\documentclass[11pt,oneside,openany]{book}
\usepackage{needspace}
\usepackage{cmap}
\usepackage[T1]{fontenc}
\usepackage{amsmath,amssymb,amsthm,geometry,booktabs,longtable,listings,array}
\usepackage{lmodern}
\usepackage{mathpazo}
\usepackage[expansion=false]{microtype}
\usepackage{tikz}
\usepackage[font=small,labelfont=bf]{caption}
\usepackage{fancyhdr}
\usepackage[hidelinks,bookmarksnumbered]{hyperref}
\hypersetup{pdftitle={Uniformly Prime Graphs: A Comprehensive Study},
 pdfauthor={Jing Zhang and Yuan Li}}
\newtheorem{theorem}{Theorem}[chapter]
\newtheorem{lemma}[theorem]{Lemma}
\newtheorem{proposition}[theorem]{Proposition}
\newtheorem{corollary}[theorem]{Corollary}

\theoremstyle{definition}
\newtheorem{definition}{Definition}[chapter]
\theoremstyle{remark}
\newtheorem{remark}[theorem]{Remark}
\newtheorem{example}[theorem]{Example}
\title{Uniformly Prime Graphs: A Comprehensive Study}
\author{Jing Zhang \and Yuan Li}
\definecolor{CoverInk}{HTML}{18374A}
\definecolor{CoverTeal}{HTML}{147C82}
\definecolor{CoverWash}{HTML}{E8F3F2}
\makeatletter
\renewcommand*\l@section{\@dottedtocline{1}{1.5em}{3.2em}}
\def\@makechapterhead#1{%
  \vspace*{12pt}%
  {\parindent\z@\raggedright\normalfont
    \ifnum\c@secnumdepth>\m@ne
      \if@mainmatter
        {\large\sffamily\bfseries\color{CoverTeal}\@chapapp\space\thechapter\par}%
        \vskip 10pt
      \fi
    \fi
    \interlinepenalty\@M
    {\huge\bfseries\color{CoverInk}#1\par}%
    \vskip 8pt
    {\color{CoverTeal}\hrule height 0.55pt}%
    \vskip 22pt
  }}
\def\@makeschapterhead#1{%
  \vspace*{12pt}%
  {\parindent\z@\raggedright\normalfont
    \interlinepenalty\@M
    {\huge\bfseries\color{CoverInk}#1\par}%
    \vskip 8pt
    {\color{CoverTeal}\hrule height 0.55pt}%
    \vskip 22pt
  }}
\newcommand{\partroadmap}{}
\def\@part[#1]#2{%
  \ifnum\c@secnumdepth> -2\relax
    \refstepcounter{part}%
    \addcontentsline{toc}{part}{\thepart\hspace{1em}#1}%
  \else
    \addcontentsline{toc}{part}{#1}%
  \fi
  \markboth{}{}%
  {\centering\normalfont\interlinepenalty\@M
    {\color{CoverTeal}\rule{0.72\textwidth}{0.7pt}\par}%
    \vskip 23pt
    {\Large\sffamily\bfseries\color{CoverTeal}\partname\nobreakspace\thepart\par}%
    \vskip 14pt
    {\Huge\bfseries\color{CoverInk}#2\par}%
    \vskip 24pt
    {\color{CoverTeal}\rule{0.30\textwidth}{0.5pt}\par}%
    \vskip 18pt
    \def\@currentlabelname{#2}%
    \partroadmap
    \par
  }%
  \@endpart}
\newcommand{\bookcover}{%
  \normalfont\normalsize
  \thispagestyle{empty}%
  \noindent\begin{minipage}[c][0.94\textheight][s]{\textwidth}
  \centering
  {\color{CoverTeal}\rule{0.88\textwidth}{1.1pt}\par}
  \vspace{1.15cm}
  {\color{CoverInk}\fontsize{37}{42}\selectfont\bfseries
   Uniformly Prime\\[1pt] Graphs\par}
  \vspace{0.33cm}
  {\color{CoverInk}\fontsize{22}{26}\selectfont\itshape A Comprehensive Study\par}
  \vspace{0.72cm}
  {\fontsize{14}{18}\selectfont Jing Zhang \quad\textcolor{CoverTeal}{\textperiodcentered}\quad Yuan Li\par}
  \vfill
  \begingroup
  \phantomsection\def\@currentlabel{F}\label{fig:frontispiece}%
  \addcontentsline{lof}{figure}{\protect\numberline{F}Frontispiece: A uniformly prime odd-cycle fork}%
  \begin{tikzpicture}[scale=1.07,
    vertex/.style={circle,draw=CoverInk,fill=white,line width=.8pt,
      font=\fontsize{12}{14}\selectfont,minimum size=7.6mm,inner sep=1pt},
    accent/.style={vertex,fill=CoverWash,draw=CoverTeal,line width=1.1pt},
    edge/.style={draw=CoverInk,line width=.95pt,line cap=round},
    jump/.style={draw=CoverTeal,line width=1.8pt,line cap=round}]
    \node[accent] (c0) at (0,-1.64) {7};
    \foreach \i/\lab in {1/8,2/9,3/10,4/11,5/12,6/13}{
      \node[vertex] (c\i) at ({-90+360*\i/7}:1.64) {\lab};
    }
    \foreach \i in {0,...,5}{\pgfmathtruncatemacro{\j}{\i+1}\draw[edge] (c\i)--(c\j);}
    \draw[edge] (c6)--(c0);
    \node[vertex] (t) at (0,-2.51) {6};
    \node[accent] (b) at (0,-3.39) {5};
    \draw[edge] (c0)--(t)--(b);
    \node[vertex] (l1) at (-.98,-4.02) {4};
    \node[vertex] (l2) at (-1.96,-4.65) {3};
    \node[vertex] (l3) at (-2.94,-5.28) {2};
    \node[vertex] (r1) at (.98,-4.02) {14};
    \node[vertex] (r2) at (1.96,-4.65) {15};
    \node[vertex] (r3) at (2.94,-5.28) {16};
    \draw[edge] (b)--(l1)--(l2)--(l3);
    \draw[jump] (b)--(r1);
    \draw[edge] (r1)--(r2)--(r3);
  \end{tikzpicture}\par
  \vspace{0.20cm}
  {\small\color{CoverInk}\textsc{Frontispiece}\ \textemdash\ A coprime labeling of $F_{7,2;3,3}$ on $[2,16]$.\par}
  \endgroup
  \vfill
  {\color{CoverTeal}\rule{0.45\textwidth}{.5pt}\par}
  \vspace{0.32cm}
  {\small\scshape\color{CoverInk} The exact extremal edge density\par}
  \vspace{0.24cm}
  {\color{CoverInk}\Large
  $\displaystyle
  \lim_{N\to\infty}\frac{\operatorname{ex}_{\rm UP}(N)}{N^2}
  =\lim_{N\to\infty}\frac{\operatorname{ex}_{\rm UP}^{\rm conn}(N)}{N^2}
  =\frac{3}{\pi^2}$\par}
  \vspace{0.45cm}
  {\color{CoverTeal}\rule{0.88\textwidth}{1.1pt}\par}
  \end{minipage}\par
  \clearpage
}
\makeatother

\begin{document}
\frontmatter
\bookcover
\chapter*{Eleven principal results}
\addcontentsline{toc}{chapter}{Eleven principal results}
\begingroup\small\linespread{0.86}\selectfont
\noindent A graph is uniformly prime if it admits a bijective vertex labeling by every interval of consecutive positive integers of its order, with adjacent labels coprime. 
\begingroup
\setlength{\parskip}{0pt}
\begin{enumerate}
\setlength{\itemsep}{0pt}
\setlength{\parsep}{0pt}
\setlength{\topsep}{5pt}
\item \textbf{Exact extremal density.} The unrestricted (also connected) edge coefficient is $3/\pi^2$; bipartite and triangle-free, $2/\pi^2$; $K_4$-free, $83/(32\pi^2)$. Above the triangle-free threshold the minimum triangle count is asymptotic to $e^{-\gamma}\eta N^3/\log\log(1/\eta)$ in the stated regime (Theorem~\ref{thm:upg-sharp-triangle-supersaturation}). The large-clique deficit is $e^{-2\gamma}/(2r(\log r)^2)+o(1/(r(\log r)^3))$; Theorem~\ref{thm:exact-four-cut} determines the four-colorable coefficient. Theorem~\ref{thm:bound352} narrows the unrestricted five-clique-free interval. The $K_5$-free candidate is sharp under last-cut saturation or a positive one-source density allowance (Theorem~\ref{thm:k5-positive-source}), and also under a mean degree-product bound on missing residual pairs (Theorem~\ref{thm:k5-rooted-mean}). Theorem~\ref{thm:k5-split} gives a two-cut alternative. Theorem~\ref{thm:k5-signed-pattern} uses only interclass patterns, with refinements in Theorems~\ref{thm:k5-shared} and~\ref{thm:k5-interval-core}. Theorem~\ref{thm:k5-selected-support} bounds the selected mass by missing residual edges. Theorems~\ref{thm:k5-arbitrary-portions} and~\ref{thm:k5-portion-converse} give a sharp deficit bound and a criterion for the completion formula. Theorem~\ref{thm:k5-unconditional-portions} retains the sharp residual coefficient without any auxiliary protection.
\item \textbf{Universal induced extensions.} Every graph has connected uniformly prime induced hosts of all large orders, and single-leaf hosts with $2$-connected core at all large even orders (Theorem~\ref{thm:one-leaf-induced}). The exact degree budget for connected hosts is $\max\{2,\Delta+\epsilon\}$, with $\epsilon$ detecting a $\Delta$-regular component. Simultaneous hosts for degree-$d$ targets ($d\ge3$) at fixed feasible degree have logarithmic order $(d/2-1)n\log n+O(n)$ (Theorem~\ref{thm:degree-bounded-simultaneous}, Corollary~\ref{cor:disconnected-degree-budget}).
\item \textbf{Exact pendant-path augmentation.} For connected non-uniformly-prime $G$, the count is $1$ if $d=n-2\alpha\le0$, otherwise $d$ or $d+1$ by the one-neighbor criterion (Theorem~\ref{thm:pendant-exact-deficit}). For large $n$, $K_n$ at $n-2$ distinct path roots has minimum host order $2^{n-2}+2$ (Theorem~\ref{thm:clique-min-order}); path--cycle products have exact counts (Theorem~\ref{thm:cartesian-path-cycle-eta}).
\item \textbf{Template complexity.} Chromatic cost is $\gamma_t(\prod_{p<r}K_p)\sim e^\gamma r$, attained at growing girth or sharp edge scale $N(\log N)^{\pi(r-1)}$. Bounded pathwidth and degree give linear hosts of constant budget (Theorem~\ref{thm:linear-pathwidth-template-host}); bounded-degree trees have $n^{1+o(1)}$ four-template tree hosts (Corollary~\ref{cor:four-template-near-linear-trees}). Maximum cover size is $\exp(N^{1+o(1)})$. Verification and subcover selection are coNP- and $\Sigma_2^{\mathsf P}$-complete even for paths.
\item \textbf{Trees and diameter.} All trees with at most four leaves work (Corollary~\ref{cor:four-leaf-complete}). Through order $25$ only stars of orders $17$--$25$ and fully subdivided stars of orders $21,23,25$ fail; $\delta(20),\ldots,\delta(25)=3,5,3,5,3,5$ (Theorems~\ref{thm:first-nonstar}, \ref{thm:census23}--\ref{thm:census25}). Rooted-piece trees have sublinear diameter regimes; terminal extensions of all trees are linear (Corollaries~\ref{cor:rooted-module-diameter}, \ref{cor:linear-tree-terminal-homeomorphism}). Recursive mixed-prime trees have $\tau\le6$ (Corollary~\ref{cor:recursive-six}).
\newpage
\item \textbf{Subdivided stars.} Fully subdivided stars work exactly through nine legs. With at least one short leg, one, two, three and four subdivided edges give maximal admissible orders $46,90,156,312$, respectively, with gaps at $41$ and $285$--$287$ (Theorems~\ref{ps:th:main}, \ref{ps:th:secondgap}). Spiders with $\Delta=N-o(N)$ and diameter $O(\log\log N)$ have linear template lower bounds (Theorem~\ref{thm:near-star-short-spiders}).
\item \textbf{Unicyclic graphs with two paths.} The independence criterion classifies all forks and common-root graphs (Corollary~\ref{cor:all-common-and-stem}). Adjacent even-cycle roots always work; long arcs have a linear cutoff (Theorem~\ref{thm:adjacent-even-complete}, Corollary~\ref{cor:linear-long-arcs}).
\item \textbf{Rooted operations.} Five-leaf triangular expansions with a pendant path work exactly for odd path lengths (Theorem~\ref{thm:five-leaf-triangular-all-roots}). Common pendant paths preserve uniform primality at every length; fixed common lengths suffice even for arbitrary bounded-degree cores (Corollary~\ref{cor:bounded-degree-constant-corona}). Unequal lengths first fail at tree order $21$; bipartiteness characterizes eventual universal preservation (Theorem~\ref{thm:mixed-tree-first-failure}, Corollary~\ref{cor:arbitrary-profile-bipartite}).
\item \textbf{Dyadic theory.} Bounded-degree cacti have polynomial induced spans without a cycle-length bound (Theorem~\ref{thm:weighted-cactus}), whereas subdivided cubic expanders force stretched-exponential two-template host order (Corollary~\ref{cor:expander-two-template-gap}). Recognition is NP-complete on planar degree-four graphs and FPT by cycle rank, also inducedly; planar subdivisions of lengths at least two embed inducedly, and theta short-path profiles are classified. Triangle-free edge scales are $(2/3)n\log_2 n$ and $(1/2)n\log_2 n$; induced equality at $n=2^r$ uniquely gives the cube, of span $1+\lfloor4n^2/15\rfloor$ (Theorem~\ref{thm:dyadic-cube-rigidity}); parity augmentation for connected graphs of minimum degree at least two is $2\xi(G)-n$ (Theorem~\ref{thm:shortcut-exact}).
\item \textbf{Dense limits and random graphs.} All limits are coupled subgraphons of $W$; motif and spectral stability have sharp logarithmic losses. In $G(N,c/N)$, success holds with high probability for $c\le1.82$ and exponential failure for $c\ge3.88$. Multiround exchanges give a logarithmic-depth obstruction and a variational exclusion criterion (Corollary~\ref{cor:random-multiround-depth}, Theorem~\ref{thm:random-multiround-exclusion}).
\item \textbf{Recognition and sparse enumeration.} The minimum edge deletions needed for uniform primality can be estimated within $\eta N^2$ in deterministic polynomial time for fixed $\eta>0$. For $p=o(1)$ and $Np\to\infty$, the logarithm of the probability of uniform primality is $-(1/2-3/\pi^2+o(1))pN^2$. Forbidding a fixed graph $F$ containing a cycle incurs an additional exponential penalty when $p\ge cN^{-1/d_2}$ for fixed $c>0$, where $d_2$ is the maximum $2$-density of $F$ (Theorems~\ref{thm:recognition501}--\ref{thm:penalty501}).
\end{enumerate}
\endgroup
\endgroup
\clearpage
\chapter*{Abstract and overview}
\addcontentsline{toc}{chapter}{Abstract and overview}
A uniformly prime graph admits a coprime vertex labeling by every interval of consecutive positive integers of its order. This monograph develops the structural, arithmetic, extremal and algorithmic theory of this property. We classify trees through order $25$, prove that all trees with at most four leaves are uniformly prime, and obtain unrestricted classifications and extension theorems for major families of spiders, unicyclic graphs and cacti. For two-ended path insertions with suitable root access, a linear sufficient bound replaces the previous logarithmic loss; prime-power scaffolds classify further odd-cycle families. Residue-domain recursion yields prime-power child-order criteria for rooted trees and exact four-template mixed-prime spine families with arbitrarily many branch vertices. A recursive continuation-path theorem allows nested side trees of unbounded order and compatible changes between distinct supporting primes, giving a six-template class with a linear-time recognition test for the criterion. Spiders with only two leg lengths attain degree $N-O_\varepsilon(N^{1/2+\varepsilon})$ and diameter $O_\varepsilon(\log\log N)$, with linear template lower bounds. The least sufficient diameter for trees is nonmonotone; we give growing lower bounds and sublinear sufficient diameters for spiders and trees with suitably rooted bounded-order pieces. We determine the exact pendant-path augmentation number for connected graphs and explicitly evaluate it for arbitrary Cartesian products of paths and cycles, balanced complete multipartite graphs, and powers of normal Cayley graphs using a marked independence-graph criterion. Nontrivial connected Cartesian products themselves cannot be uniformly prime. We construct universal connected induced extensions with factor-two transfer for dense symmetric cores of independence number at most ten and linear-order core-profile hosts for certain graphs of unbounded average degree, determine the sharp logarithmic host-order exponent $1-1/\chi_f(F)$ in terms of the fractional chromatic number for balanced blow-ups of every fixed connected graph $F$ with an edge, and prove preservation of uniform primality under common pendant paths of every positive length. Every bounded-degree graph, even a non-uniformly-prime one, admits a uniformly prime induced host by attaching fixed equal pendant paths, with length depending only on the maximum degree. For bipartite cores of bounded degeneracy, a fixed number of selected pendant paths of either parity suffice at linear lengths, without a maximum-degree bound; for trees a single terminal extension preserves the homeomorphism type. Under a bounded pendant-leg condition degree-preserving linear hosts also have bounded additive diameter. Unequal lengths first fail for tree cores at augmented order $21$, whereas bipartiteness characterizes universal preservation for sufficiently long profiles. Single odd exceptions to unit attachments preserve uniform primality through core order $16$ and on vertex-transitive uniformly prime cores of unrestricted order. For arbitrary cores, the exact independence criterion for comparable pendant lengths of either parity holds at polynomial block orders $O_{R,\varepsilon}(n^{2+\varepsilon})$, with logarithmic bounds for bounded degree and constant bounds under suitable bounded-bandwidth orderings. For arbitrary bounded-degree connected cores with a spare degree at one prescribed vertex, a single attached tree yields degree-preserving hosts of every sufficiently large linear order, giving an exact asymptotic maximum-degree budget without a bipartiteness assumption. The budget extends to disconnected cores and increases by one precisely for a saturated regular component (apart from the minimum budget two). Every graph also has induced hosts of all sufficiently large even orders with exactly one leaf and one bridge, a $2$-connected core, and maximum degree at most $\max\{4,\Delta+2\}$; the sufficient order at fixed degree is $O_\Delta(n\log(2n)\log\log(4n))$. Simultaneous induced universality for all graphs of order at most $n$ and fixed maximum degree $d\ge3$, at any fixed host degree at least $d+1$, has sharp logarithmic order $(d/2-1)n\log n+O(n)$; the same scale is attained at degree $d$ if saturated regular components are excluded.

Uniform sieve and prime-separation methods yield sharp arithmetic and graph extremal bounds. The normalized maximum edge counts, with or without connectivity, tend to $3/\pi^2$ in general, $2/\pi^2$ in the bipartite and triangle-free classes, and $83/(32\pi^2)$ in the $K_4$-free class. The four-colorable coefficient is exactly $38623373/(13934592\pi^2)$, with linear edit stability in intervals. The same coefficient holds for $K_5$-free graphs within a sufficiently small positive quadratic edge-deletion distance of four-colorability. For $K_5$-free interval subgraphs with sufficiently small missing-edge density on the first two prime cuts, the sharp coefficient is $38623373/(13934592\pi^2)$ and there is a linear edit-stability bound. The same sharp value holds globally if the last canonical cross cut is asymptotically saturated, mixed compatible source quartets with a missing crossing edge are sparse, or missing edges are sufficiently concentrated on the parity cut. It also holds under a fixed positive allowance on internal edges in either residual class, with no restriction on the interclass missing-edge densities. A further sufficient condition bounds the mean product of conditional source degrees over missing residual pairs. Splitting the interaction between two cuts gives separate conditional tests for stability. Positive excess requires a positive proportion of samples with both internal edges and exactly two or three missing interclass pairs in specified positions. Averaging over twenty-six additional slots sharing a common core strengthens the interclass stability criterion. Simultaneous finite equality forces a common balanced bipartition, and the interval sampling law admits a strictly smaller conditional bound. The selected pairs admit a fixed bipartition, while their actual neighborhoods yield a further deficit estimate. Exact weighted cuts of the small types determine the limiting bipartite fraction $4398977/6778175$ inside the residual class $C$. For interval portions we prove a sharp uniform deficit estimate for arbitrary bipartite index graphs and characterize when the full list of possible internal edges is asymptotically attainable. The sharp deficit coefficient on the residual cut holds for arbitrary fixed portion graphs even with unrestricted auxiliary deletions. Just above the triangle-free extremal edge density, the minimum number of triangles is asymptotic to $e^{-\gamma}\eta N^3/\log\log(1/\eta)$ for edge excess $\eta N^2$ in the quantitative transfer regime; the same sharp onset holds in the dense limit class and uniformly in intervals in a wider regime. A quantitative initial-prime reduction reduces asymptotically saturated cuts to smaller-clique extrema on rough labels, with a near-linear error in the missing-edge density. As the allowed clique order grows, the deficit from the unrestricted density is $e^{-2\gamma}/(2r(\log r)^2)$ with vanishing $1/(r(\log r)^3)$ term, even for sequential prime cuts. We obtain exact quadratic enumeration rates, second-order asymptotics and prime-support stability for restricted smooth-difference constructions, and the maximal template-complexity scale $\exp(N^{1+o(1)})$. Every connected bounded-degeneracy core has linear-order induced hosts with $\log\tau=O_D(\sqrt{n/\log(2n)})$ by a sampled cover of coprime injections. For bounded treewidth and maximum degree we obtain $O(n^{1+\varepsilon})$ induced hosts with constant template budget for every fixed $\varepsilon>0$; for bounded pathwidth and maximum degree we obtain linear-order hosts with constant template complexity. For bounded-pathwidth trees the linear-order host can be a tree with just two templates. For every fixed degree bound, all trees admit uniformly prime tree extensions of order $n^{1+o(1)}$ with at most four templates and a bounded degree increase, using only two primes in the arithmetic embedding. Bounded treewidth alone cannot ensure a constant budget. Bounded prime-support size characterizes families admitting induced hosts of bounded template complexity. Subdivided cubic expanders admit linear-order unrestricted hosts but require stretched-exponential order for any host with at most two templates, although such hosts exist. A coprimality-refined Dickman envelope quantitatively bounds template complexity at every fixed positive edge density. The minimum template complexity at chromatic number $r\ge2$ is exactly the total domination number of the direct product of complete graphs indexed by primes below $r$ (with the empty-product convention), giving a linear chromatic lower bound and connected extremizers with clique number $r$. At this minimum only mandatory primes can occur. For each fixed $r\ge3$, connected $r$-chromatic graphs of bounded degree and girth $\Omega_r(\log\log N)$ attain the minimum at every sufficiently large order, even with independence number $\lceil N/2\rceil$. A fixed-port transfer preserves the girth and chromatic number of smooth-difference cores and eliminates the divisibility restriction in the sharp connected edge scale $N(\log N)^{\pi(r-1)}$. The excess over the chromatic minimum controls the number of additional supporting primes. For each fixed budget $k\ge3$, sufficiently large edge-extremal graphs have balanced bipartitions, while the absence of such a bipartition reduces the sharp edge scale to $N(\log N)^{\lfloor k/2\rfloor}$. The sharp triangle-free dyadic edge scales are $(2/3)n\log_2 n$ for ordinary embeddings and $(1/2)n\log_2 n$ for induced embeddings, with an exact binary-weight formula in the latter case. At powers-of-two orders the induced extremizer is uniquely the hypercube, whose exact induced span is $1+\lfloor4n^2/15\rfloor$ for $n$ vertices, rather than its ordinary span $n$. Every tree of maximum degree $D\ge2$ has an induced dyadic embedding of span at most $n^{D+1}$; bounded bridge-piece graphs admit polynomial induced spans and a common two-template host. Weighted median splits of cycles give common parity-template hosts of order $n^{O(D)}$ for cacti of maximum degree $D$, including intersecting and odd cycles. Supplied template-cover verification is coNP-complete and selection of a small supplied subcover is $\Sigma_2^{\mathsf P}$-complete, even on paths with two supporting primes per template; one-prime verification is polynomial. We prove NP-completeness of specified planar dyadic recognition problems, polynomial recognition for bounded domination number and fixed-parameter recognition in cycle rank, including induced recognition. Induced subdivisions with prescribed lengths at least two exist when the length-three edges span at most three times the order on every vertex subset, in particular on all planar base graphs; twice-subdivided complete graphs of sufficiently large order exclude unrestricted universality. Induced generalized theta graphs have an exact mixed short-path classification, with eight minimal induced obstructions: at nonadjacent hubs the length-three maximum drops from six to three and one as zero, one and two length-two paths are added; at adjacent hubs the length-four maxima are four, four, three and zero. All bipartite outerplanar graphs embed inducedly. Parity augmentation for connected graphs of minimum degree at least two is exactly a constrained dyadic-span problem with degree-two shortcuts. The all-length column-block grid widths have odd part one, three or five exactly; unrestricted orders include grids with both odd parts seven, by dyadic folding of an explicit square. All rectangular grids have parity-template extensions using fewer than $5mn/3$ added vertices. The full dense limit class consists exactly of graphons dominated by the arithmetic kernel after coupling, even with connectivity. This gives simultaneous motif extrema and a clique-count stability bound with sharp double-logarithmic loss. The maximum adjacency spectral radius is asymptotic to $0.6784622524\ldots N$, with sharp double-logarithmic stability relative to the edge deficit. For fixed edge probability, conditioned uniformly prime graphs concentrate exponentially around thinned extremal interval hosts, with explicit arithmetic graphons for the unrestricted and four-clique-free classes and an exact prescribed-edge enumeration exponent. We approximate edge-deletion distance in polynomial time at fixed additive tolerance on the quadratic scale and determine sparse enumeration rates at diverging mean degree. For fixed $c>0$ the probability of uniform primality in $G(N,c/N)$ tends to one for $c\le1.82$ and decays exponentially for $c\ge3.88$.

The chapters distinguish general structural proofs and arithmetic estimates from finite classifications supported by supplementary certificates. The eleven principal results at the beginning of the book and the introductory reading guide provide routes through the monograph.

\par\bigskip
\noindent\textbf{Authors and affiliations.}
Jing Zhang, Department of Mathematics, Governors State University, University Park, Illinois 60484, USA (\texttt{jzhang@govst.edu}); Yuan Li, Department of Mathematics, Winston-Salem State University, Winston-Salem, North Carolina 27110, USA (\texttt{liyu@wssu.edu}).
\par\medskip
\noindent\textbf{2020 Mathematics Subject Classification.} 05C78, 05C05, 05C35, 05C38, 11A05, 11N35, 11N36.
\par\medskip
\noindent\textbf{Keywords.} uniform prime labeling, coprime labeling, trees, perfect binary trees, caterpillars, unicyclic graphs, cactus graphs, square chains, induced embeddings, rooted extensions, two-terminal graphs, arithmetic templates, smooth numbers, Jacobsthal's function, prime separation, uniform interval sieve, rough integers, cross-coprime sets, tadpole graphs, extremal graph theory, pendant-path augmentation, complete graphs, chromatic number, template complexity, Cartesian products, grid graphs, integer distance graphs, dyadic span. 
\clearpage
\makeatletter
\renewcommand{\@pnumwidth}{2.1em}
\makeatother
\tableofcontents
\clearpage
\phantomsection
\addcontentsline{toc}{chapter}{List of Figures}
\listoffigures
\clearpage
\chapter*{Index of definitions}
\addcontentsline{toc}{chapter}{Index of definitions}
\label{nav:definition-index}
Formal definitions are numbered by chapter, independently of the theorem sequence. The index follows the order of the exposition; the final column gives the page where the definition appears.
\small
\begin{longtable}{@{}p{0.64\textwidth}rr@{}}
\toprule Concept & Definition & Page \\
\midrule
\endfirsthead
\toprule Concept & Definition & Page \\
\midrule
\endhead
\bottomrule
\endfoot
\addlinespace[0.7em]
\multicolumn{3}{@{}l}{\textbf{Foundations and structural theory}} \\*
Graphs, induced and spanning subgraphs & \ref{def:graph-conventions} & \pageref{def:graph-conventions} \\
Uniform primality and prescribed-interval labelings & \ref{def:uniform-primality} & \pageref{def:uniform-primality} \\
Paths, cycles and attached trees & \ref{def:basic-families} & \pageref{def:basic-families} \\
Independence, clique and coloring parameters & \ref{def:graph-parameters} & \pageref{def:graph-parameters} \\
Interval coprimality graph & \ref{def:interval-graph} & \pageref{def:interval-graph} \\
Offset templates and template complexity & \ref{def:offset-template} & \pageref{def:offset-template} \\
Prime-support size and induced-host template budget & \ref{def:smooth-support-augmentation} & \pageref{def:smooth-support-augmentation} \\
Parity templates & \ref{def:parity-template} & \pageref{def:parity-template} \\
Canonical interval template & \ref{def:canonical-template} & \pageref{def:canonical-template} \\
Edge-deletion profile & \ref{def:edge-deletion} & \pageref{def:edge-deletion} \\
\addlinespace[0.7em]
\multicolumn{3}{@{}l}{\textbf{Arithmetic tools}} \\*
Coprime representatives and graph-constrained selection & \ref{def:block-selection} & \pageref{def:block-selection} \\
Sifted integer sets and sieve product & \ref{def:sifted-set} & \pageref{def:sifted-set} \\
Rough integers & \ref{def:rough} & \pageref{def:rough} \\
Noncoprimality conflict graph & \ref{def:conflict} & \pageref{def:conflict} \\
Degeneracy ordering & \ref{def:degeneracy} & \pageref{def:degeneracy} \\
Cross-coprime classes and multipartite interval capacity & \ref{def:cross-coprime} & \pageref{def:cross-coprime} \\
Prime-color eligibility & \ref{def:prime-eligibility} & \pageref{def:prime-eligibility} \\
Weighted prime allocation & \ref{def:weighted-allocation} & \pageref{def:weighted-allocation} \\
Prime-covering function & \ref{def:prime-cover} & \pageref{def:prime-cover} \\
Minimax coprime-subset function & \ref{def:minimax-coprime} & \pageref{def:minimax-coprime} \\
Typical-start coprime-subset function & \ref{def:typical-coprime} & \pageref{def:typical-coprime} \\
\addlinespace[0.7em]
\multicolumn{3}{@{}l}{\textbf{Graph families and local constructions}} \\*
Rooted attachment and one-leaf corona & \ref{def:corona} & \pageref{def:corona} \\
Uniform pendant-leaf expansion of a backbone & \ref{def:backbone} & \pageref{def:backbone} \\
Smooth integers and differences & \ref{def:smooth} & \pageref{def:smooth} \\
Rooted attachment clusters & \ref{def:cluster} & \pageref{def:cluster} \\
Local cluster witness & \ref{def:local-witness} & \pageref{def:local-witness} \\
Length-two spiders & \ref{def:length-two-spider} & \pageref{def:length-two-spider} \\
Perfect binary tree & \ref{def:perfect-binary} & \pageref{def:perfect-binary} \\
General spiders and one-subdivided stars & \ref{def:general-spider} & \pageref{def:general-spider} \\
Partially subdivided stars & \ref{ps:def} & \pageref{ps:def} \\
Uniform caterpillar & \ref{def:uniform-caterpillar} & \pageref{def:uniform-caterpillar} \\
Tadpoles and two-arm triangles & \ref{def:tadpole-triangle} & \pageref{def:tadpole-triangle} \\
Distinct-root and fork two-leaf graphs & \ref{def:two-leaf-forms} & \pageref{def:two-leaf-forms} \\
Independence-admissible graphs & \ref{def:independence-admissible} & \pageref{def:independence-admissible} \\
Accessible root labels & \ref{def:root-access} & \pageref{def:root-access} \\
Signed intervals and reflection & \ref{def:signed-interval} & \pageref{def:signed-interval} \\
Tripods and branch grafts & \ref{def:tripod-graft} & \pageref{def:tripod-graft} \\
Parity-respecting coprime labeling & \ref{def:strict-parity} & \pageref{def:strict-parity} \\
Four-leaf tree types & \ref{def:four-leaf-types} & \pageref{def:four-leaf-types} \\
Three-branch trees & \ref{def:three-branch-tree} & \pageref{def:three-branch-tree} \\
Odd accessibility at a root & \ref{def:odd-accessibility} & \pageref{def:odd-accessibility} \\
Two-ended path insertion & \ref{def:path-insertion} & \pageref{def:path-insertion} \\
Structural paths, reserved cores and units & \ref{def:structural-units} & \pageref{def:structural-units} \\
Interior-cycle split & \ref{def:interior-cycle-split} & \pageref{def:interior-cycle-split} \\
Admissible jump prime & \ref{def:admissible-jump-prime} & \pageref{def:admissible-jump-prime} \\
Two-boundary access & \ref{def:two-boundary-access} & \pageref{def:two-boundary-access} \\
Prime-color partition property & \ref{def:prime-color-partition} & \pageref{def:prime-color-partition} \\
Overlapping Hamiltonian layout & \ref{def:overlapping-hamiltonian} & \pageref{def:overlapping-hamiltonian} \\
Crossed-arc layout & \ref{def:crossed-arc-layout} & \pageref{def:crossed-arc-layout} \\
Overlapping-edge layout & \ref{def:overlap-edge-layout} & \pageref{def:overlap-edge-layout} \\
Three-arm triangles & \ref{def:three-arm-triangles} & \pageref{def:three-arm-triangles} \\
Cycle chains & \ref{def:cycle-chain} & \pageref{def:cycle-chain} \\
\pagebreak[3]
\addlinespace[0.7em]
\multicolumn{3}{@{}l}{\textbf{Extensions, templates and embeddings}} \\*
Pendant-path augmentation and induced-extension cost & \ref{def:augmentation} & \pageref{def:augmentation} \\
Induced host and cycle-preserving extension & \ref{def:induced-host} & \pageref{def:induced-host} \\
Bandwidth & \ref{def:bandwidth} & \pageref{def:bandwidth} \\
Two-terminal uniform primality & \ref{def:two-terminal} & \pageref{def:two-terminal} \\
Prime support and forbidden residues of a template & \ref{def:prime-support} & \pageref{def:prime-support} \\
Parity extension cost, dyadic embeddings and span & \ref{def:dyadic-span} & \pageref{def:dyadic-span} \\
Dyadically orderable graphs & \ref{def:dyadic-order} & \pageref{def:dyadic-order} \\
Degree-two shortcuts and constrained dyadic span & \ref{def:shortcut-span} & \pageref{def:shortcut-span} \\
\addlinespace[0.7em]
\multicolumn{3}{@{}l}{\textbf{Extremal theory and enumeration}} \\*
Extremal functions for uniform primality & \ref{def:extremal-functions} & \pageref{def:extremal-functions} \\
Three-prime distance graph & \ref{def:three-prime-distance} & \pageref{def:three-prime-distance} \\
Arbitrary smooth distance sets & \ref{def:smooth-distance} & \pageref{def:smooth-distance} \\
Restricted smooth-difference extremal function & \ref{def:restricted-extremal} & \pageref{def:restricted-extremal} \\
Primorial Jacobsthal function & \ref{def:jacobsthal} & \pageref{def:jacobsthal} \\
Exact small-prime divisor patterns & \ref{def:exact-pattern} & \pageref{def:exact-pattern} \\
Grouped prime patterns and their product distribution & \ref{def:group-pattern} & \pageref{def:group-pattern} \\
Extremal functions with a template budget & \ref{def:template-extremal} & \pageref{def:template-extremal} \\
Labeled enumeration functions & \ref{def:enumeration} & \pageref{def:enumeration} \\
\end{longtable}
\addtocounter{table}{-1}
\normalsize
\clearpage

\mainmatter

\renewcommand{\partroadmap}{%
\label{nav:part:foundations}\label{nav:part:structure}
  \begin{minipage}{0.83\textwidth}
  \centering
  {\small\sffamily\bfseries\color{CoverTeal} Chapters in this part\par}
  \vspace{8pt}
  \renewcommand{\arraystretch}{1.02}
  \begin{tabular}{@{}>{\color{CoverTeal}\bfseries}r p{0.70\textwidth}@{}}
\ref{nav:chap:foundations} & \hyperref[nav:chap:foundations]{Foundations of uniform primality} \\[3pt]
\ref{nav:chap:obstructions} & \hyperref[nav:chap:obstructions]{Structural obstructions} \\[3pt]
  \end{tabular}
  \end{minipage}}
\part{Foundations and structural theory}

\chapter{Foundations of uniform primality}\label{nav:chap:foundations}

\section{Introduction}\label{nav:sec:intro}

\subsubsection*{Historical development}
\noindent\textbf{Graph labeling.} Graph labeling assigns numerical values to vertices, edges, or both, subject to prescribed conditions. Rosa's vertex valuations~\cite{Rosa1967} helped initiate its modern systematic study; Gallian's dynamic survey~\cite{uni:Gallian} records hundreds of labeling techniques and thousands of papers. Classical applications of numbered graphs include coding, communication-network addressing, circuit layout and crystallography~\cite{BloomGolomb1977}. Here the relevant constraint is arithmetic compatibility between adjacent vertex labels.

\medskip\noindent\textbf{Prime labeling.} Introduced by Tout, Dabboucy and Howalla~\cite{ToutDabboucyHowalla1982} following Entringer's ideas, a prime labeling of a graph $G$ of order $n$ is a bijection $f:V(G)\to[1,n]$ such that $\gcd(f(u),f(v))=1$ for every edge $uv$. The labels themselves need not be prime. Entringer's tree conjecture motivated extensive work: Pikhurko~\cite{Pikhurko2007} proved the result through order 50 and an asymptotic embedding theorem, Haxell, Pikhurko and Taraz~\cite{uni:Haxell} settled sufficiently large trees, and Robertson and Small~\cite{cat:RobertsonSmall2009} developed related coprime-map constructions. Special tree families include perfect and complete binary trees~\cite{FuHuang1994,Chang2014}. Ho's recent 323-page preprint (submitted October 1, 2026; revised October 5) announces a computer-assisted proof of the full Entringer--Tout conjecture~\cite{cat:Ho2026}. No proof in this monograph depends on that announcement. For other graph families, see Gallian's survey and Schroeder's work, including the published correction to the claimed $2$-regular characterization~\cite{uni:Gallian,uni:Schroeder,SchroederCorrection2024}. Minimum coprime, odd-prime and total prime labelings impose different requirements~\cite{AsplundFox2019,Lee2020Minimum,KomarullahEtAl2026,YoussefAlmoreed2020,CarterFox2022,FoxSpaeth2026}.

\medskip\noindent\textbf{$k$-prime labeling.} Vaidya and Prajapati~\cite{tree:VaidyaPrajapati2011} introduced the prescribed-start problem in 2011: replace $[1,n]$ by $[k,k+n-1]$ in the definition of prime labeling. Subsequently, prescribed-interval constructions were studied for cycle-connected graphs, unions of paths, graph operations, caterpillars, combs, cyclic snakes and theta graphs~\cite{ArockiamaryVijayalakshmi2019,ArockiamaryVijayalakshmi2020Paths,ArockiamaryVijayalakshmi2025Paths,VijayalakshmiArockiamary2021Operations,ChaurasiyaEtAl2021Study,ChaurasiyaEtAl2021Note,ArockiamaryVijayalakshmi2023Snakes,ArockiamaryVijayalakshmi2023Theta}. Abughneim and Abughazaleh~\cite{cat:AbughneimAbughazaleh2024} gave small-order classifications and studied cycles; Bani Mostafa and Ghorbani~\cite{BaniMostafaGhorbani2021} determined Hamiltonicity in consecutive-interval coprimality graphs. Such results are important antecedents of the all-start problem. Their hypotheses matter: an unrestricted comb formula in~\cite[Theorem 3.3]{ChaurasiyaEtAl2021Study} fails at even starts (selecting the odd member of each pair repairs that construction), and the ladder assertion in~\cite[Theorem 3.5]{ChaurasiyaEtAl2021Note} fails for $C_4$ on $[3,6]$. The term ``uniform'' in ordinary prime labelings of uniform cycle snakes~\cite{BediOllisRamesh2023} describes the structure of the snakes, not the starting integer.

\medskip\noindent\textbf{Uniform prime labeling.} In \emph{Uniform prime labeling trees}, Zhang and Li~\cite{tree:ZhangLi2026} introduced uniform prime labeling as a graph property in its own right (received March 21, 2026; published August 19, 2026). Writing $\mathcal P_k$ for the class of $k$-prime graphs, the uniformly prime class is
\[
 \boxed{\mathcal P_{\rm UP}=\bigcap_{k\ge1}\mathcal P_k.}
\]
Their paper proved the exact star classification, uniform primality for trees of sufficiently large diameter relative to their order and for all trees through order eight, and posed fundamental structural questions. Their subsequent work on universal implications among $k$-prime classes~\cite{ZhangLiImplications2026} shows how the prescribed-start classes differ. Throughout this monograph we distinguish earlier family-specific all-start constructions from the general study of uniform primality as a structural property.

\subsubsection*{The mathematical problem}
Uniform primality is strictly stronger than ordinary primality. The four-cycle admits a prime labeling but not a labeling on $[3,6]$, because the label 6 has only one coprime neighbor in that interval. Every star is prime, whereas stars of order at least 17 are not uniformly prime~\cite{tree:ZhangLi2026}, a consequence of the classical consecutive-integer results of Pillai, Brauer and related work~\cite{tree:Pillai1940,tree:Brauer1941,tree:GhorpadeRam2012}. A connected uniformly prime graph with at least three vertices must have a pendant vertex (Lemma~\ref{uni:lem:forcedendpoint}). Thus even basic structural obstructions arise from requiring arbitrary translates. Conversely, a uniformly prime graph need not be sparse, and the class is induced-subgraph universal.

Theorem~\ref{thm:trees-through-seventeen} answers Question~1 of Zhang and Li~\cite[Section~4, p.~107]{tree:ZhangLi2026} affirmatively. Every tree of order at most $16$ is uniformly prime. Theorem~\ref{thm:first-nonstar} extends the classification through order $21$. At each order from $17$ to $20$ the star is the unique exception up to isomorphism. At order $21$ the only two exceptions are the star and the spider obtained by subdividing every edge of $K_{1,10}$ once. Theorem~\ref{thm:diameter-nonmonotone} shows that at order $22$ the star is again the unique exception. Consequently the conjectured monotonicity of the uniform prime diameter threshold fails, since $\delta(21)=5>3=\delta(22)$. Theorem~\ref{thm:census23} classifies order $23$: only the star and the fully subdivided eleven-leg star fail, so $\delta(23)=5$. At order $24$, the star is again the only exception (Theorem~\ref{thm:census24}), giving $\delta(24)=3$ and the alternating sequence $3,5,3,5,3$ at orders $20$ through $24$. Theorem~\ref{thm:census25} completes the order-$25$ classification: only the star and the fully subdivided twelve-leg star fail. Hence $\delta(25)=5$, extending the alternating sequence to orders $20$ through $25$. Beyond these finite classifications, Theorem~\ref{thm:diameter-growth} proves that $\delta(n)$ tends to infinity and is bounded below by a positive constant multiple of $\log n\,\log\log\log n/\log\log n$ for all sufficiently large orders. The proof uses prime covering and broom trees, and Corollary~\ref{cor:long-even-spider-obstructions} gives a related parity obstruction for all-even spiders of growing diameter. Theorem~\ref{thm:spider-general-sublinear} and Corollary~\ref{thm:spider-diameter-sublinear} prove a sublinear sufficient diameter $O(n^{2/3}(\log n)^{8/3})$ for arbitrary spiders, without restrictions on their leg lengths or multiplicities, and Theorem~\ref{thm:two-hub-batch} extends the common long-leg reservoir to trees with two branching vertices at even distance, as well as certain odd distances. Corollary~\ref{cor:diameter-deficit-diverges} shows that $n-\delta(n)\to\infty$ for arbitrary trees. The same reservoir extends to arbitrary numbers of rooted uniformly prime pieces of controlled order, with an odd-root condition in the all-even regime, yielding sublinear diameter bounds with unbounded branching (Theorem~\ref{thm:rooted-module-reservoir}, Corollary~\ref{cor:rooted-module-diameter}).

Theorem~\ref{ps:th:diamgap21} determines exactly when all double stars of a given order are uniformly prime. It yields twelve orders with exceptions at diameters two and four but none at diameter three. The double-star argument, the endpoint splitting lemma and the refined order-$25$ proof are also presented in our companion paper~\cite{tree:II385}.

This tension between arithmetic necessity and constructive flexibility motivates the monograph. The main parameters measure the number of offset patterns, the cost of extensions and the density of admissible graphs. In particular, the universally quantified interval start is essential: constructing an embedding into a single arithmetic host is not the same as constructing a fixed uniformly prime host.

\subsubsection*{Principal contributions}
The eleven principal results at the beginning of the book summarize the main conclusions. Bounded light depth and Wood's pathwidth partition theorem yield linear-order hosts of constant template budget at bounded pathwidth and degree. A three-smooth rounding construction gives four-template tree extensions of order $n^{1+o(1)}$ for all bounded-degree trees (Theorem~\ref{thm:linear-pathwidth-template-host}, Corollary~\ref{cor:four-template-near-linear-trees}). The universal induced-extension theorem can enforce a single leaf and a $2$-connected core at all sufficiently large even orders, attaining the minimum possible number of bridges (Theorem~\ref{thm:one-leaf-induced}). The minimum chromatic template cost is attained by connected bounded-degree graphs of girth $\Omega_r(\log\log N)$ at every sufficiently large order, and the sharp connected edge scale holds without divisibility restrictions (Theorems~\ref{thm:chromatic-high-girth-minimum} and~\ref{thm:chromatic-minimum-edge}). For structural trees, a recursive mixed-prime continuation-path theorem extends the spine construction to unbounded nested branching and gives six-template families with a linear-time criterion test (Theorem~\ref{thm:recursive-mixed-prime}, Corollaries~\ref{cor:recursive-six} and~\ref{cor:recursive-mixed-unrooted}). A sharp arithmetic supersaturation law determines the first triangle-density growth above the triangle-free threshold, with an exact constant and a double-logarithmic loss (Theorems~\ref{thm:upg-sharp-triangle-supersaturation}, \ref{thm:upg-triangle-density-onset}). In the dyadic setting, a logarithmic-depth block-product construction further shows that fixed vertex-transitive block hosts may be reused on regions of the same quotient color, and weighted median splits give polynomial induced spans for bounded-degree cacti with arbitrary cycle lengths (Theorem~\ref{thm:weighted-cactus}). We emphasize here three connections that unify those results.

\begin{itemize}
\item \textbf{Structure and extensions.} Necessary conditions from coprimality graphs guide constructions for trees, unicyclic graphs and cacti. The complete classifications of length-two spiders, trees with at most four leaves, common-root unicyclic forks and five-leaf triangular expansions illustrate the interplay of structural parameters with parity and arithmetic. The distinct-root boundary scaffold retains an entire short cycle arc and allows either parity of the remaining interval, yielding unbounded prime-power-offset families at attachment distances up to four (Theorem~\ref{thm:distinct-root-scaffolds}). Flexible block boundaries and three separated prime jumps give a sufficient linear bound for long two-ended insertions under the same root-access hypotheses, without arithmetic restrictions on the inserted path length (Theorem~\ref{thm:linear-two-ended-insertion} and Corollary~\ref{cor:linear-long-arcs}). A residue-domain boundary recursion works with any fixed prime support, generalizes the dyadic child-order criterion to all prime powers, and proves sharp four-template results for infinite mixed-prime spine families (Theorem~\ref{thm:residue-domain-binary}, Corollaries~\ref{cor:prime-child-order} and~\ref{cor:mixed-prime-spine-exact-four}). The linear selected-path theorem removes the degree bound for bipartite cores of bounded degeneracy; its tree specialization preserves the suppressed tree under terminal lengthening (Theorem~\ref{thm:linear-degenerate-bipartite-paths}, Corollary~\ref{cor:linear-tree-terminal-homeomorphism}). Rather than classify a given graph in isolation, the universal induced-embedding theorem and exact pendant-path augmentation theorem transform arbitrary graphs into uniformly prime graphs with controlled extensions. A marked independence-graph refinement yields exact pendant-path counts for path--cycle products and products of balanced complete multipartite graphs; normal Cayley powers also have exact counts (Theorems~\ref{thm:cartesian-marked-independence}, \ref{thm:cartesian-path-cycle-eta}, \ref{thm:cartesian-multipartite-eta}, Corollary~\ref{cor:cartesian-cayley-eta}). Theorems~\ref{thm:interval-fixed-transfer} and~\ref{thm:minimax-host-equivalence} compare connected host orders with interval injection thresholds. For cliques $h(K_n)/H_c(n)\to1$ along all orders (Theorem~\ref{thm:point476}). The bounded-run-budget repair extends the factor-two transfer to vertex-transitive cores with independence number at most ten (Corollary~\ref{cor:factor-two-symmetric}). Two-scale coprime selection also gives linear-order hosts for certain graphs of growing degeneracy and chromatic number, using sparse remainders and exceptional cores (Theorem~\ref{thm:two-scale-host}). A simultaneous roughness-weight estimate upgrades this to a core-profile theorem: the host order is $O(Q(G)+(D+1)^2\log^2(D+2))$, where $Q(G)=\max_k |V(C_k(G))|\log^2(k+2)$, with linear-order examples of unbounded average degree (Corollary~\ref{cor:core-profile-host}). For bounded degeneracy $D$, a comparison of greedy selection distributions and finite residue covering give linear-order cycle-preserving hosts of template complexity $\exp(O_D(\sqrt{n/\log(2n)}))$ (Corollary~\ref{cor:sampled-linear-host}). Smooth-support transfer characterizes bounded induced-host template budgets through bounded prime-support size. A size-weighted preorder embedding of bounded-width tree partitions yields $O(n^{1+\varepsilon})$ hosts with constant template budgets for bounded treewidth and degree, and the $S$-unit equation shows that bounded treewidth alone does not suffice (Theorems~\ref{thm:smooth-support-transfer}, \ref{cor:treewidth-small-template-host}, and Proposition~\ref{prop:template-codegree}). The independent-set prime allocation extends color-class bounds to arbitrary fixed templates, giving the sharp order $m(\log(2m))^{1-1/\chi_f(F)}$ for balanced blow-ups of a fixed connected graph $F$ with an edge (Theorem~\ref{thm:fractional-host}, Corollary~\ref{cor:fractional-balanced-host}). The universal common-path theorem proves that adjoining a pendant path of any fixed positive length at every vertex of a uniformly prime graph preserves uniform primality. Prime-divisor endpoint repair and exact periodic path states remove all restrictions on the common length (Theorem~\ref{thm:common-path-universal}). Geometric differences, disjoint clique neighborhoods and label switching now prove that disregarding a fixed finite set of primes suffices for all bounded-degree graphs. This yields constant common pendant lengths for arbitrary bounded-degree cores (Theorem~\ref{thm:bounded-degree-relaxed-universal}, Corollary~\ref{cor:bounded-degree-constant-corona}). In contrast, unequal attachments first fail on a ten-vertex star core at augmented order $21$; the sharp failing short profile is repaired by extending its central arm by one or two edges. Bipartiteness is necessary and sufficient for eventual preservation under all length profiles (Corollary~\ref{cor:arbitrary-profile-bipartite}, Theorems~\ref{thm:mixed-tree-first-failure} and~\ref{thm:mixed-star-short-repair}). Marked boundary access permits one exceptional rooted factor at prime-power block order, and opposite-parity bridging with thirty finite repairs settles a single arbitrary odd exception to the unit profile on every uniformly prime core of order at most sixteen (Theorems~\ref{thm:one-exception-factor}, \ref{thm:odd-exception-sixteen}). A uniform local criterion for remote-prime exchange reduces all-start preservation at arbitrary even block order to two bounded path checks, giving the new lengths for arbitrary cores of finite relaxed complexity with $O_q(n/\log(2n))$ template multipliers (Theorem~\ref{thm:common-odd-local-criterion}). Flexible two-block repairs coupled with graph-constrained sieve selection give polynomial sufficient orders for comparable pendant lengths of either parity on arbitrary cores, with the exact independence obstruction preserved and sharper degree--bandwidth bounds (Theorems~\ref{thm:even-path-corona-bandwidth}, \ref{thm:mixed-path-corona-poly}). For relaxed cores the fraction of uncertified starts also decays exponentially in common even block order (Theorem~\ref{thm:even-path-affine-coverage}).
\item \textbf{Extremal structure and arithmetic resources.} The eight-label extraction and single-tree attachment establish the exact maximum-degree budget $\max\{2,\Delta+\mathbf1_{\rm regular}\}$ for arbitrarily large connected induced hosts, with linear sufficient orders at fixed degree (Theorem~\ref{thm:degree-preserving-general}, Corollary~\ref{cor:degree-host-exact}). For a simultaneous host containing all bounded-degree cores through order $n$, the situation differs: at fixed host degree the sharp logarithmic order is $(d/2-1)n\log n+O(n)$ for maximum target degree $d\ge3$ (Theorem~\ref{thm:degree-bounded-simultaneous}); the disconnected-core degree budget is exact as well (Corollary~\ref{cor:disconnected-degree-budget}). The exact chromatic-cost theorem identifies the minimum template complexity with a total domination number of a prime product; reciprocal least-common-multiple clique positions realize the converse, even on connected graphs. Its relaxed version allows arbitrary ignored prime sets coming from a step $q$ (Theorems~\ref{thm:relaxed-chromatic-domination}, \ref{thm:chromatic-total-domination}). Eliminating supporting primes by matching strengthens the chromatic bound to a support-rigidity theorem; hypercube block shifts and the one-leaf corona attain the sharp edge scale at the minimum chromatic budget (Theorems~\ref{thm:chromatic-support-rigidity}, \ref{thm:chromatic-minimum-edge}). The exact extremal density theorem resolves the main quadratic edge-count problem, including connected graphs and restricted clique classes. The quantitative initial-prime reduction (Theorem~\ref{thm:initial-prime-reduction}) identifies the limiting saturated-cut coefficient with a smaller-clique extremum on rough labels and gives a near-linear missing-edge error. A high-moment estimate for the primewise source coupling excludes improvement when either of the two residual classes has sufficiently small positive internal-edge density, with no interclass saturation assumption, and gives edit stability (Theorem~\ref{thm:k5-positive-source}). Joint charging gives the same global conclusion and edit stability when mixed host-compatible source quartets are sparse (Corollary~\ref{cor:k5-joint-sparse}). A reweighted local rule further proves saturation and stability when the last canonical cross cut is asymptotically saturated or mixed compatible source quartets with a missing crossing edge are sparse (Corollary~\ref{cor:k5-last-cut-saturation}). The residual triangle-free extremum on labels prime to six is exact; the five-clique-free candidate coefficient is sharp when the first two prime cuts are asymptotically saturated (Theorem~\ref{thm:residual-turan-exact}, Corollary~\ref{cor:k5-saturated-prime-cuts}). A strict fractional transversal coupling gives local stability of the full cut; global residual rigidity then yields linear stability under a fixed positive missing-edge allowance on the first two prime cuts (Theorems~\ref{thm:k5-full-local-saturation}, \ref{thm:k5-residual-global-stability}, Corollary~\ref{cor:k5-initial-localization}). The large-clique arithmetic Tur\'an deficit has a vanishing second-order term, even for the restricted sequential cuts, and uniformly for interval hosts when $r(\log r)^2=o(\log N)$ (Theorem~\ref{cor:sequential-cut-large-r}). Within the smooth-difference constructions, Theorem~\ref{thm:smooth-second-order} and Corollary~\ref{cor:sm-second-stability} determine the second logarithmic term and the asymptotically optimizing prime support, also under connectivity. The density proof transfers arithmetic host densities to fixed uniformly prime graphs and yields exact enumeration rates (Corollaries~\ref{cor:actual-upg-density} and~\ref{cor:upg-enumeration-exact}). At the same time, the template-complexity theory quantifies how much freedom in choosing labelings is necessary: the exact scale of the maximum template complexity and the exact two-template extremal function and fixed-budget leading coefficients (Theorems~\ref{thm:template-double-log-density}, \ref{thm:two-template-extremal} and~\ref{thm:template-leading-constant}) reveal markedly different behaviors under bounded and growing template budgets. The coprimality-refined Dickman envelope (Theorem~\ref{thm:coprime-smooth-envelope}, Corollary~\ref{cor:inverse-coprime-dickman}) gives the upper density $3\rho(1/\delta)/\pi^2$ at double-logarithmic template exponent $\delta$ and a quantitative inverse bound, forcing exponent one at the unrestricted extremal density. For every fixed budget $k\ge3$, the unrestricted and connected extremizers eventually admit balanced bipartitions; in contrast, the absence of a balanced bipartition forces the sharp smaller scale $N(\log N)^{\lfloor k/2
floor}$ (Theorems~\ref{thm:template-nonbip-leading}, \ref{thm:template-triangle-bip-leading}).
\item \textbf{High-degree spiders.} The two-length construction of Theorem~\ref{thm:near-star-short-spiders} realizes almost maximal degree with doubly logarithmic diameter and template complexity between linear and quasipolynomial, uniformly at every sufficiently large order.
\item \textbf{Algorithms and probability.} The multiround private-neighbor exchange theorem localizes failures at short odd cycles and allows logarithmic depth in sparse graphs; its fixed-depth pairing entropy gives a general exclusion criterion (Theorem~\ref{thm:random-multiround-exchange}, Corollary~\ref{cor:random-multiround-depth}, Theorem~\ref{thm:random-multiround-exclusion}). A path-slot construction realizes arbitrary finite-domain clauses, proving coNP-completeness of supplied-cover verification and $\Sigma_2^{\mathsf P}$-completeness of selecting a supplied subcover; two supporting primes per template suffice in both cases (Theorems~\ref{thm:path-cover-coNP}, \ref{thm:path-subcover-complexity}). The subset verification algorithm has no subexponential-in-template-count replacement under ETH (Corollary~\ref{cor:path-cover-eth}). A radix difference encoding and edge expansion give a uniform stretched-exponential span obstruction for embeddings with a single supporting prime, yielding subcubic bipartite examples with linear unrestricted hosts and stretched-exponential two-template host lower bounds (Theorem~\ref{thm:expander-one-prime-span}, Corollary~\ref{cor:expander-two-template-gap}). The entire dense uniformly prime limit class is characterized by domination of the arithmetic graphon after coupling; all fixed motif maxima are simultaneous, and clique-count stability has sharp double-logarithmic loss (Theorems~\ref{thm:upg-limit-class}, \ref{thm:upg-motif-stability}). Spectral extremality has the same unique limit and a sharp single power of the double-logarithmic loss (Theorem~\ref{thm:upg-spectral-stability}, Corollary~\ref{cor:upg-spectral-radius}). At order $2^r$ the induced triangle-free dyadic edge extremum has a unique isomorphism type, the hypercube, with exact minimum induced span $1+\lfloor4^{r+1}/15\rfloor$ (Theorem~\ref{thm:dyadic-cube-rigidity}). Signed dyadic separation at weighted centroids gives polynomial induced spans for bounded-degree trees and graphs with bounded bridge pieces, and a single two-template uniformly prime host for each bounded class and input order (Theorems~\ref{thm:dyadic-induced-tree-poly}, \ref{thm:dyadic-bridge-pieces-poly}, Corollary~\ref{cor:dyadic-common-tree-host}). Modular periodicity reduces the all-start quantifier to finitely many residue classes, while support restrictions and dyadic embeddings give effective recognition methods for particular subclasses. The triangle-free extremal edge scales for arbitrary dyadic position sets differ between ordinary and induced embeddings: the leading constants are $2/3$ and $1/2$ in units of $n\log_2 n$, with an exact binary-weight formula in the induced case and a stability refinement in the ordinary case (Theorems~\ref{thm:dyadic-triangle-free-extrema}, \ref{thm:dyadic-induced-triangle-free-extrema}). We establish NP-completeness for specified dyadic recognition problems (Theorems~\ref{thm:dyadic-np-planar-degree4} and~\ref{thm:dyadic-induced-np-planar}), not for unrestricted uniform-prime recognition. At bounded domination number both ordinary and induced dyadic recognition are polynomial, by a strip description with bounded exceptional positions and separate placement of generic components (Theorem~\ref{thm:dyadic-domination-poly}). Private-coordinate paths preserve inducedness under long-path addition and give fixed-parameter induced recognition in cycle rank; prescribed subdivision lengths at least two are realized whenever the length-three edge subgraph has maximum average degree at most six, whereas twice-subdivided cliques $K_n$ with $n\ge2821$ obstruct unrestricted universality (Theorems~\ref{thm:dyadic-induced-subdivision-lengths}, \ref{thm:dyadic-length-three-obstruction} and~\ref{thm:dyadic-induced-feedback-edge-fpt}). The full induced theta classification gives sharp mixed short-path profiles both with and without a direct hub edge, and exactly eight minimal induced obstructions. Even-cycle edge attachments preserve induced embeddability, including bipartite outerplanar graphs (Theorem~\ref{thm:dyadic-induced-theta-full}, Corollary~\ref{cor:dyadic-induced-theta-obstructions}). The exact parity-augmentation formula for connected graphs of minimum degree at least two reduces the problem to degree-two shortcuts and a linear-forest obstruction (Theorem~\ref{thm:shortcut-exact}, Corollary~\ref{cor:shortcut-linear-forest}). Unique dyadic cut matchings yield the exact all-length column-block width classification by odd parts one, three and five; a genuinely non-column-block square of width seven gives an infinite unrestricted family by dyadic folding. The general grid augmentation bound is fewer than $5mn/3$ added vertices (Theorems~\ref{thm:dyadic-column-complete}, \ref{thm:dyadic-seven-grids} and Corollary~\ref{cor:grid-mu}). The conditional dense-graph theorem gives exponential concentration around thinned extremal interval hosts for all fixed clique and coloring restrictions, explicit limit kernels in the unrestricted and four-clique-free cases, and exact enumeration at prescribed edge densities (Theorem~\ref{thm:conditional-dense-structure}, Corollaries~\ref{cor:conditional-fixed-size} and~\ref{cor:conditional-arithmetic-kernels}). The random-graph results establish the scale $p\asymp1/N$: parity-sensitive attachment packing with a refined prime-weight count gives convergence to uniform primality for $c\le1.82$ in $G(N,c/N)$, and the leaf-reduced private-neighbor exchange obstruction gives exponential exclusion for $c\ge3.88$ (Theorems~\ref{thm:random-kernel-lower-182}, \ref{thm:random-exchange-exclusion}). At diverging mean degree the sparse probability and counting rates follow from truncating the prime coordinates. The same method yields additive approximation of deletion distance, while a subgraph overlap estimate locates the exponential penalty for forbidding a fixed graph containing a cycle (Theorems~\ref{thm:recognition501}--\ref{thm:penalty501}).
\end{itemize}

\subsubsection*{Arithmetic foundations and proof methods}
The number-theoretic questions underlying uniform primality have a substantial independent history. Pomerance and Selfridge~\cite{PomeranceSelfridge1980} proved Newman's conjecture on coprime matchings with an initial interval; Bohman and Peng and Pomerance~\cite{BohmanPeng2022,Pomerance2022} studied related bounded-range matchings. The minimax coprime-subset problem in unrestricted intervals goes back to Erd\H{o}s and Selfridge~\cite{ErdosSelfridge1971}; McNew~\cite{McNew2020} established a lower bound of order $\sqrt N/\log N$, and its connection to prime covering was developed by Erd\H{o}s and Richards~\cite{ErdosRichards1977}. Berkove and Brilleslyper~\cite{BerkoveBrilleslyper2022} investigate cliques and spanning complete bipartite subgraphs of interval coprimality graphs. Related extremal questions for sets of integers were studied by Erd\H{o}s and S\'ark\"ozy and by S\'ark\"ozy~\cite{ErdosSarkozy1993,Sarkozy1999}. Recent work addresses the structure and spectrum of the initial coprimality graph and exact coprime Ramsey numbers~\cite{Banerjee2025,DuXiDengMa2026}; Batta and Hajdu~\cite{BattaHajdu2026} study quantitative induced representations in common-factor graphs on initial intervals.

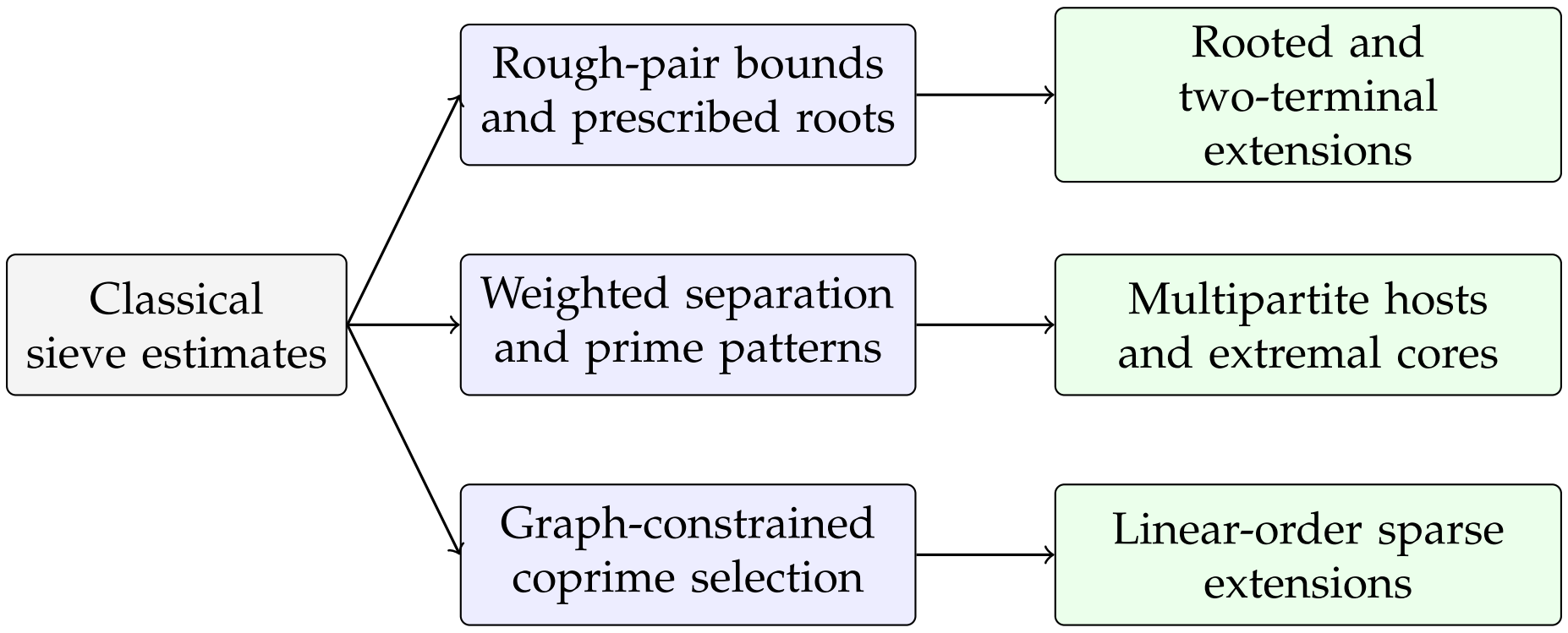
\begin{figure}[htbp]
\centering
\begin{tikzpicture}[font=\small, stage/.style={draw,rounded corners=2pt,align=center,text width=3.3cm,minimum height=1.1cm}, result/.style={stage,text width=3.7cm,fill=green!8}, tool/.style={stage,text width=2.4cm,fill=gray!9}]
\node[tool] (sieve) at (0,0) {Classical\\sieve estimates};
\node[stage,fill=blue!7] (rough) at (4.0,1.8) {Rough-pair bounds\\and prescribed roots};
\node[stage,fill=blue!7] (weighted) at (4.0,0) {Weighted separation\\and prime patterns};
\node[stage,fill=blue!7] (graph) at (4.0,-1.8) {Graph-constrained\\coprime selection};
\node[result] (extension) at (8.85,1.8) {Rooted and two-terminal\\extensions};
\node[result] (extremal) at (8.85,0) {Multipartite hosts\\and extremal cores};
\node[result] (linear) at (8.85,-1.8) {Linear-order sparse\\extensions};
\foreach \target in {rough,weighted,graph}
  \draw[->,semithick] (sieve.east)--(\target.west);
\draw[->,semithick] (rough)--(extension);
\draw[->,semithick] (weighted)--(extremal);
\draw[->,semithick] (graph)--(linear);
\end{tikzpicture}
\caption[Arithmetic tools and their graph applications]{The arithmetic selection theorems are intermediate results about consecutive integers, derived using classical number-theoretic estimates and independently applicable to graph constructions.}
\label{fig:arithmetic-contributions}
\end{figure}

The arithmetic chapters use classical sieve inputs~\cite{FordSieve2023,MontgomeryVaughan2026} to derive selection results in arbitrary translated intervals. In particular, we bound noncoprime pairs of rough integers uniformly, choose mutually coprime representatives in prescribed reduced classes and blocks, and establish weighted prime separation and sharp multipartite capacities. We also distinguish worst-case guarantees from typical-start asymptotics: the mean absolute deviation estimate for the maximum coprime-subset size has a two-term expansion (Theorem~\ref{thm:average-coprime}), without resolving the sharp worst-case minimax order. The arithmetic selection results are independent of the graph constructions for which they were developed, as illustrated in Figure~\ref{fig:arithmetic-contributions}.

The constructive chapters complement these analytic methods with arithmetic backbones, local attachment clusters, parity templates and finite residue-cover arguments. Where a classification depends on finite computations, the proof specifies the reduced domain and the certificate conditions, and the supplementary verification programs check accepted witnesses rather than merely report search success. The caterpillar constructions in Sections~\ref{nav:sec:backbones}, \ref{nav:sec:caterpillars} and~\ref{nav:sec:large-caterpillars}, together with their verification appendices, incorporate material from Yuan Li's manuscript \emph{Arithmetic Block Constructions for Uniform Prime Labelings of Caterpillars}; the underlying solo-manuscript contribution is attributed to Yuan Li.

\subsubsection*{Potential applications}
Uniform primality models a robustness requirement in arithmetic allocation problems: neighboring objects must receive coprime integers, and the available distinct labels form an arbitrary consecutive interval. For example, if neighboring periodic processes have coprime periods $r,s$, the Chinese remainder theorem makes every pair of time residues occur once in an interval of $rs$ integer steps. An induced extension can accommodate a prescribed interaction graph, while template complexity measures the number of offset patterns needed when the available interval changes. Dynamic coprime labeling~\cite{TonapiPaquin2026} addresses a related but distinct quantifier and transformation model. These are prospective mathematical applications, not claims about deployed systems, noninterference, or simultaneous independence of all processes.

\subsection{Guide to the organization and selective reading}\label{sec:reading-guide}
The seven parts are organized by mathematical dependencies as well as by subject (Table~\ref{tab:reading-guide}). The definitions following this introduction and the Index of Definitions (page~\pageref{nav:definition-index}) supply the common terminology. Readers interested in structural classifications may proceed from Parts I and II to Part III, using the proof references for any additional prerequisites. Those interested in augmentation and induced embeddings will find the principal results in Part IV; template and computational questions lead naturally to Parts V and VII. For extremal theory, the arithmetic selection methods in Part II provide background for Part VI. The appendices and supplementary certificates accompany the relevant proofs, and the final chapter synthesizes the principal results. These routes are guides, not assertions that every proof is independent of chapters omitted from a particular route.

\begin{table}[htbp]
\centering
\small
\setlength{\tabcolsep}{5pt}
\renewcommand{\arraystretch}{1.18}
\begin{tabular}{@{}c c p{0.73\linewidth}@{}}
\toprule
Part & Chapters & Subject and role \\
\midrule
\ref{nav:part:foundations} & \ref{nav:chap:foundations}--\ref{nav:chap:obstructions} & \textbf{Foundations and structural theory.} Labelings, periodicity, templates, necessary conditions and deletion profiles. \\
\ref{nav:part:arithmetic} & \ref{nav:chap:sieve-selection}--\ref{nav:chap:backbones} & \textbf{Arithmetic foundations.} Uniform sieves, selection, prime separation, typical intervals and arithmetic backbone methods. \\
\ref{nav:part:trees} & \ref{nav:chap:clusters}--\ref{nav:chap:cactus} & \textbf{Graph families.} Trees, spiders, caterpillars, unicyclic structures, grafts, simultaneous paths and cacti. \\
\ref{nav:part:pendant} & \ref{nav:chap:augmentation}--\ref{nav:chap:two-terminal} & \textbf{Extension theory.} Pendant paths, induced hosts, size bounds, cycle preservation and two-terminal operations. \\
\ref{nav:part:templates} & \ref{nav:chap:templates}--\ref{nav:chap:dyadic} & \textbf{Template and dyadic theory.} Modular covers, prime supports, parity constraints and distance embeddings. \\
\ref{nav:part:extremal} & \ref{nav:chap:smooth-extremal}--\ref{nav:chap:template-extremal} & \textbf{Extremal theory.} Smooth differences, dense core constructions, template budgets and density constraints. \\
\ref{nav:part:recognition} & \ref{nav:chap:recognition-random}--\ref{nav:chap:questions} & \textbf{Further developments.} Recognition, enumeration, probability and conclusions. \\
\bottomrule
\end{tabular}
\caption{Organization of the chapters and the mathematical role of each part.}
\label{tab:reading-guide}
\end{table}

\clearpage
\section{Definitions}\label{nav:sec:definitions}
\subsection*{Notation and conventions}
We use $n$ for the order of a given graph and $N$ for the order of a larger host or extension when both occur. In a statement involving just one order, either symbol may be used. The interval start is usually $a$ (or $k$ in the historical notation for $k$-prime labeling). Intervals of labels are sets of integers; in analytic estimates intervals may instead be real intervals whose integer points are counted. All logarithms are natural unless an explicit base is indicated; in particular, $\log_2$ is the binary logarithm. Iterated logarithms are written $\log\log x$, $\log\log\log x$, and so on.

\begingroup\small\setlength{\tabcolsep}{5pt}\renewcommand{\arraystretch}{1.08}
\noindent\begin{tabular}{@{}p{0.26\linewidth}p{0.71\linewidth}@{}}
\toprule
\textbf{Notation} & \textbf{Meaning}\\\midrule
$V(G),E(G),e(G)$ & Vertex set, edge set, and $e(G)=|E(G)|$.\\
$\alpha(G),\omega(G),\chi(G)$ & Independence, clique, and chromatic numbers.\\
$\deg_G(v),\delta(G),\Delta(G)$ & Vertex degree, minimum degree, maximum degree.\\
$P_n,C_m,\operatorname{Cube}_d$ & Path on $n$ vertices, cycle on $m$ vertices, $d$-dimensional hypercube.\\
$I_{a,n},H_{a,n},H_I$ & Consecutive label interval, its offset coprimality graph, and coprimality graph on labels (Definition~\ref{def:interval-graph}).\\
$\mathcal Q_n$ & Canonical coprimality graph (Definition~\ref{def:canonical-template}).\\
$\mathcal P_k,\mathcal P_{\rm UP}$ & Class of $k$-prime graphs; class of uniformly prime graphs.\\
$\mathbb P_{<n},\Pi_{<n},\Pi_{\le n}$ & Primes below $n$, their product, and the product of primes at most $n$.\\
$Q_j,\omega_{\rm p}(m)$ & Product of odd primes below $j$; number of distinct prime divisors of a positive integer $m$.\\
$\pi(x),\varphi(m),\mu_{\rm Mob}(m)$ & Prime-counting, Euler totient, and M\"obius functions.\\
$\tau(G),\eta(G),\mu(G)$ & Template complexity, minimum pendant-path augmentation number, minimum new vertices in a connected uniform induced extension (Definitions~\ref{def:offset-template}, \ref{def:augmentation}).\\
$\operatorname{ed}_k(G)$ & Edge-deletion profile (Definition~\ref{def:edge-deletion}).\\
$\mu_{\rm par}(G),s_2(G)$ & Parity-extension cost and dyadic span (Definition~\ref{def:dyadic-span}).\\
$\operatorname{ex}_{\rm UP}(N), E_k(N)$ & Extremal edge counts, unrestricted and with at most $k$ templates (Definitions~\ref{def:extremal-functions}, \ref{def:template-extremal}).\\
$U(N),U^{\rm conn}(N)$,\newline $U^{\rm bip,conn}(N)$ & Labeled uniformly prime graph counts: unrestricted, connected, and connected bipartite.\\
$P_{\rm UP}(N,p)$,\newline $P_{\rm UP}^{\rm bip,conn}(N,p)$ & Corresponding uniform-primality and connected bipartite uniform-primality probabilities in $G(N,p)$.\\
\bottomrule
\end{tabular}\endgroup

The product probability mass $\mu_{\rm pat}$ used for exact prime-divisor patterns is distinct from the induced-extension parameter $\mu(G)$. Local quantities in arithmetic constructions or certificates are specified where introduced; their scope is the corresponding statement or proof.

\begin{definition}[Graphs, induced and spanning subgraphs]\label{def:graph-conventions}
All graphs considered are finite and simple unless otherwise stated. The \emph{order} and \emph{size} of a graph $G$ are $|V(G)|$ and $|E(G)|$, respectively. For $S\subseteq V(G)$, the induced subgraph $G[S]$ contains exactly the edges of $G$ with both ends in $S$; write $G-S=G[V(G)\setminus S]$. A spanning subgraph has the same vertex set as its host, but may omit edges. An induced embedding is an injection of vertices preserving both adjacency and nonadjacency.
\end{definition}

\begin{definition}[Uniform primality and prescribed-interval labelings]\label{def:uniform-primality}
For a positive integer $a$, an $a$-prime labeling of a graph $G$ of order $n$ is a bijection $f:V(G)\to\{a,a+1,\ldots,a+n-1\}$ such that $\gcd(f(u),f(v))=1$ whenever $uv\in E(G)$. The graph $G$ is $a$-prime if such a labeling exists. It is a \emph{uniformly prime graph} (UPG) if it is $a$-prime for every $a\ge1$.
\end{definition}
\begin{definition}[Paths, cycles and attached trees]\label{def:basic-families}
The path $P_n$ has $n$ vertices with edges between successive vertices, and the cycle $C_m$ ($m\ge3$) has $m$ vertices with edges between successive vertices in cyclic order. The length of a path is its number of edges. A leaf is a vertex of degree one. A rooted graph $(H,v)$ is a graph with a distinguished vertex $v$. Attaching a path of length $t$ at a vertex means identifying one endpoint of a new $t$-edge path with that vertex; the other $t$ vertices are new. A linear forest is a disjoint union of paths, including isolated vertices. A unicyclic graph is a connected graph with exactly one cycle, and a cactus graph is a connected graph in which any two distinct cycles share at most one vertex.
\end{definition}

\begin{definition}[Independence, clique and coloring parameters]\label{def:graph-parameters}
An independent set consists of pairwise nonadjacent vertices, and a clique consists of pairwise adjacent vertices. Write $\alpha(G)$ and $\omega(G)$ for the maximum sizes of these sets, respectively. The chromatic number $\chi(G)$ is the least number of independent classes in a partition of $V(G)$. A proper coloring assigns different colors to the endpoints of every edge.
\end{definition}

\begin{proposition}[Spanning-subgraph principle]
Every spanning subgraph of a uniformly prime graph is uniformly prime. Consequently every linear forest is uniformly prime.
\end{proposition}
\begin{proof}
Removing edges preserves all coprimality requirements (cf.~\cite{cat:AbughneimAbughazaleh2024}). Every linear forest on $n$ vertices embeds as a spanning subgraph of a path $P_n$, and labeling the path consecutively works for every starting label.
\end{proof}
The consecutive-interval coprimality graph is the graph studied in~\cite{BaniMostafaGhorbani2021,BerkoveBrilleslyper2022,cat:AbughneimAbughazaleh2024}.
\begin{definition}[Interval coprimality graph]\label{def:interval-graph}
The interval coprimality graph $H_{a,n}$ has vertices $0,\ldots,n-1$, with $ij$ an edge precisely when $\gcd(a+i,a+j)=1$. For the corresponding integer interval $I_{a,n}=[a,a+n-1]$, write $H_{I_{a,n}}$ for the isomorphic graph on the labels themselves, via $i\mapsto a+i$. More generally, write $H_I$ for the coprimality graph on the elements of any integer interval $I$.
\end{definition}
\begin{figure}[!htbp]
\centering
\begin{tikzpicture}[x=1cm,y=1cm,font=\small,dot/.style={circle,fill=black,inner sep=2pt},core/.style={circle,fill=blue!65!black,inner sep=2.7pt},leaf/.style={circle,fill=black!65,inner sep=1.8pt},term/.style={circle,fill=teal!70!black,inner sep=2.8pt},num/.style={circle,draw,fill=white,inner sep=1.5pt,minimum size=5.5mm},numblue/.style={num,draw=blue!70!black,fill=blue!9},numred/.style={num,draw=red!65!black,fill=red!8},boxnode/.style={rectangle,rounded corners=2pt,draw,fill=white,inner sep=3pt},blue/.style={blue!65!black,semithick},light/.style={black!60},red/.style={red!65!black,semithick}]
\coordinate (p0) at (0.000,0.500);
\coordinate (p1) at (0.800,0.500);
\coordinate (p2) at (1.600,0.500);
\coordinate (q0) at (2.200,0.500);
\coordinate (q1) at (3.000,0.500);
\coordinate (iso) at (3.600,0.500);
\coordinate (h0) at (6.700,2.000);
\coordinate (h1) at (5.574,1.350);
\coordinate (h2) at (5.574,0.050);
\coordinate (h3) at (6.700,-0.600);
\coordinate (h4) at (7.826,0.050);
\coordinate (h5) at (7.826,1.350);
\draw (p0)--(p1);
\draw (p1)--(p2);
\draw (q0)--(q1);
\draw (h0)--(h1);
\draw (h0)--(h3);
\draw (h1)--(h2);
\draw (h1)--(h3);
\draw (h1)--(h4);
\draw (h1)--(h5);
\draw (h2)--(h3);
\draw (h3)--(h4);
\draw (h3)--(h5);
\draw (h4)--(h5);
\node[dot] at (p0) {};
\node[dot] at (p1) {};
\node[dot] at (p2) {};
\node[dot] at (q0) {};
\node[dot] at (q1) {};
\node[dot] at (iso) {};
\node[num] at (h0) {10};
\node[num] at (h1) {11};
\node[num] at (h2) {12};
\node[num] at (h3) {13};
\node[num] at (h4) {14};
\node[num] at (h5) {15};
\node at (1.800,-0.100) {Linear forest};
\node at (6.700,-1.320) {$H_{10,6}$};
\end{tikzpicture}
\caption[Linear forests and the interval coprimality graph $H_{10,6}$]{A linear forest on six vertices (left) and the interval coprimality graph $H_{10,6}$ (right), with actual labels shown. An edge on the right is present exactly when its endpoints are coprime.}
\label{fig:interval-graph-example}
\end{figure}
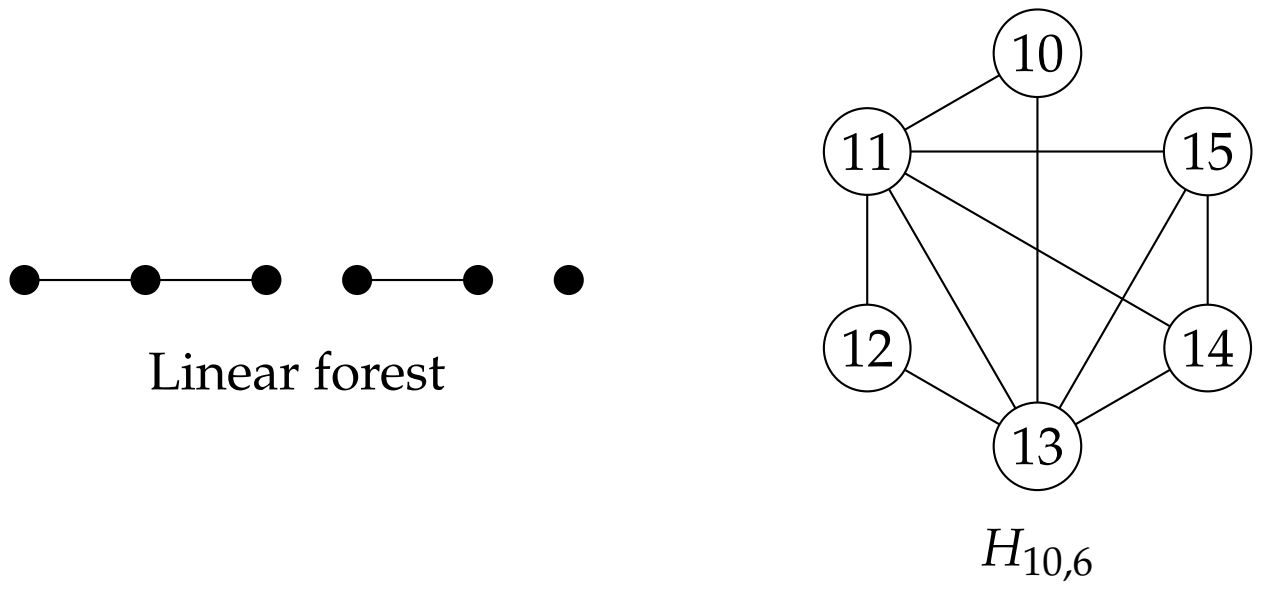

\begin{theorem}[Finite periodicity criterion]\label{uni:thm:period}
Let $\Pi_{<n}=\prod_{p<n,\ p\text{ prime}}p$. A graph $G$ of order $n$ is uniformly prime if and only if, for every $1\le a\le \Pi_{<n}$, $G$ is isomorphic to a spanning subgraph of $H_{a,n}$.
\end{theorem}
\begin{proof}
For $0\le i<j<n$, any common prime divisor of $a+i$ and $a+j$ divides $j-i<n$. Thus the edge $ij$ depends only on the residue of $a$ modulo primes less than $n$. Hence $H_{a+\Pi_{<n},n}=H_{a,n}$, and the assertion follows from the definition.
\end{proof}
Uniform primality is also preserved by disjoint unions: partition an arbitrary interval of the total order into consecutive blocks of the respective component orders and use a uniform prime labeling within each block. This observation will be used for sparse random forests in Chapter~\ref{nav:chap:recognition-random}. It does not assert the converse for an individual component of a uniformly prime graph.

\section{Offset templates}\label{nav:sec:offsets}

\begin{definition}[Offset templates and template complexity]\label{def:offset-template}
For a graph $G$ of order $N$, an \emph{offset template} is a
bijection $s:V(G)\to\{0,1,\ldots,N-1\}$.  The template is
\emph{valid at $a$} if $v\mapsto a+s(v)$ is an $a$-prime labeling.
Define $\tau(G)$ to be the least cardinality of a collection of
offset templates such that every positive integer $a$ is covered
by at least one template in the collection.  If no such collection
exists, set $\tau(G)=\infty$.
\end{definition}

\begin{definition}[Parity templates]\label{def:parity-template}
A parity template for a specified starting parity $\epsilon\in\{0,1\}$ is an offset template valid at every positive integer $a\equiv\epsilon\pmod2$. A graph admits a pair of parity templates when it has such a template for each of the two parities. A pair of parity templates is a template cover of cardinality at most two; an arbitrary two-template cover is not required by its definition to cover the two parities separately.
\end{definition}

\begin{proposition}\label{uni:prop:template-one}
For every graph $G$ of order $N\ge2$, $\tau(G)=1$ if and only if
$G$ is a linear forest (a disjoint union of paths, including isolated
vertices).
\end{proposition}
\begin{proof}
Suppose a fixed template $s$ is valid for every $a\ge1$.  If $uv$
is an edge, put $d=|s(u)-s(v)|$.  If $d>1$, choose a prime $p\mid d$
and a positive integer $a\equiv-s(u)\pmod p$.  Both endpoint labels
are then divisible by $p$, a contradiction.  Thus $d=1$ on every
edge, so $s$ embeds $G$ as a spanning subgraph of the path on
$0,1,\ldots,N-1$.  Conversely, order the components of a linear
forest consecutively and use consecutive offsets along each path.
Every edge then joins consecutive integers for all $a$.
\end{proof}

\begin{proposition}\label{uni:prop:template-period}
Let $G$ have order $N\ge2$ and put
\[
 \Pi_{<N}=\prod_{\substack{p<N\\p\text{ prime}}}p,
\]
with the empty product equal to $1$.  Then $\tau(G)<\infty$ if
and only if $G$ is uniformly prime; in that case
$\tau(G)\le \Pi_{<N}$.
\end{proposition}
\begin{proof}
For an edge $uv$ under a fixed template $s$,
\[
 \gcd(a+s(u),a+s(v))
 =\gcd(a+s(u),|s(v)-s(u)|).
\]
Every prime divisor of the positive difference is less than $N$.
Hence validity of $s$ depends only on $a\bmod \Pi_{<N}$.  If $G$ is
uniformly prime, choose a valid template for one positive representative
of each residue class; periodicity makes these at most $\Pi_{<N}$
templates cover all positive $a$.  Conversely, a covering collection
of templates supplies a prime labeling for every $a$.
\end{proof}

\chapter{Structural obstructions}\label{nav:chap:obstructions}

\section{Structural obstructions}\label{nav:sec:obstructions}
\begin{theorem}[Minimum-degree obstruction]\label{uni:thm:degree}
If $G$ has order $n\ge3$ and minimum degree at least two, then $G$ is not uniformly prime.
\end{theorem}
\begin{proof}
Take $a=\operatorname{lcm}(2,\ldots,n-1)$. The label $a$ is coprime to exactly one other label in the interval, namely $a+1$, since $\gcd(a,a+j)=j$ for $2\le j\le n-1$. Any vertex receiving $a$ therefore has degree at most one, a contradiction.
\end{proof}
\begin{lemma}[Forced endpoint at a divisible interval start]\label{uni:lem:forcedendpoint}
Let $G$ be a connected graph of order $n\ge3$ admitting an $a$-prime
labeling, where $a$ is divisible by every integer $2,\ldots,n-1$.
Then the vertex labeled $a$ is pendant and its unique neighbor is labeled
$a+1$.
\end{lemma}
\begin{proof}
For $2\le j\le n-1$ we have
$\gcd(a,a+j)=j>1$, whereas $\gcd(a,a+1)=1$.
Thus the vertex labeled $a$ has at most one neighbor, which can only be
labeled $a+1$. Connectedness and $n\ge3$ give degree at least one.
\end{proof}
\begin{corollary}
Every connected uniformly prime graph of order at least two has a pendant vertex. In particular, no connected graph of minimum degree at least two is uniformly prime.
\end{corollary}
\begin{proof}
For order two the connected graph is a single edge. For $n\ge3$, take a positive integer $a$ divisible by every integer from $1$ through $n-1$ and apply the preceding forced-endpoint lemma to an $a$-prime labeling.
\end{proof}
\begin{figure}[!htbp]
\centering
\begin{tikzpicture}[x=1cm,y=1cm,font=\small,dot/.style={circle,fill=black,inner sep=2pt},core/.style={circle,fill=blue!65!black,inner sep=2.7pt},leaf/.style={circle,fill=black!65,inner sep=1.8pt},term/.style={circle,fill=teal!70!black,inner sep=2.8pt},num/.style={circle,draw,fill=white,inner sep=1.5pt,minimum size=5.5mm},numblue/.style={num,draw=blue!70!black,fill=blue!9},numred/.style={num,draw=red!65!black,fill=red!8},boxnode/.style={rectangle,rounded corners=2pt,draw,fill=white,inner sep=3pt},blue/.style={blue!65!black,semithick},light/.style={black!60},red/.style={red!65!black,semithick}]
\coordinate (c0) at (0.000,1.500);
\coordinate (c1) at (-0.856,0.878);
\coordinate (c2) at (-0.529,-0.128);
\coordinate (c3) at (0.529,-0.128);
\coordinate (c4) at (0.856,0.878);
\coordinate (s0) at (3.000,0.000);
\coordinate (s1) at (4.150,0.000);
\coordinate (s2) at (5.300,0.000);
\coordinate (s3) at (6.450,0.000);
\coordinate (a0) at (3.575,1.100);
\coordinate (a1) at (4.725,1.100);
\coordinate (a2) at (5.875,1.100);
\draw (c0)--(c1);
\draw (c1)--(c2);
\draw (c2)--(c3);
\draw (c3)--(c4);
\draw (c4)--(c0);
\draw (s0)--(a0);
\draw (a0)--(s1);
\draw (s0)--(s1);
\draw (s1)--(a1);
\draw (a1)--(s2);
\draw (s1)--(s2);
\draw (s2)--(a2);
\draw (a2)--(s3);
\draw (s2)--(s3);
\node[core] at (c0) {};
\node[core] at (c1) {};
\node[core] at (c2) {};
\node[core] at (c3) {};
\node[core] at (c4) {};
\node[core] at (s0) {};
\node[core] at (s1) {};
\node[core] at (s2) {};
\node[core] at (s3) {};
\node[dot] at (a0) {};
\node[dot] at (a1) {};
\node[dot] at (a2) {};
\node at (0.000,-0.600) {$C_5$};
\node at (4.725,-0.600) {Triangle snake};
\end{tikzpicture}
\caption[Bare cycles and triangle snakes]{A bare cycle $C_5$ and a triangle snake with three cycles sharing consecutive cut vertices. Both have minimum degree two, so neither graph is uniformly prime.}
\label{fig:cycle-snake-obstruction}
\end{figure}
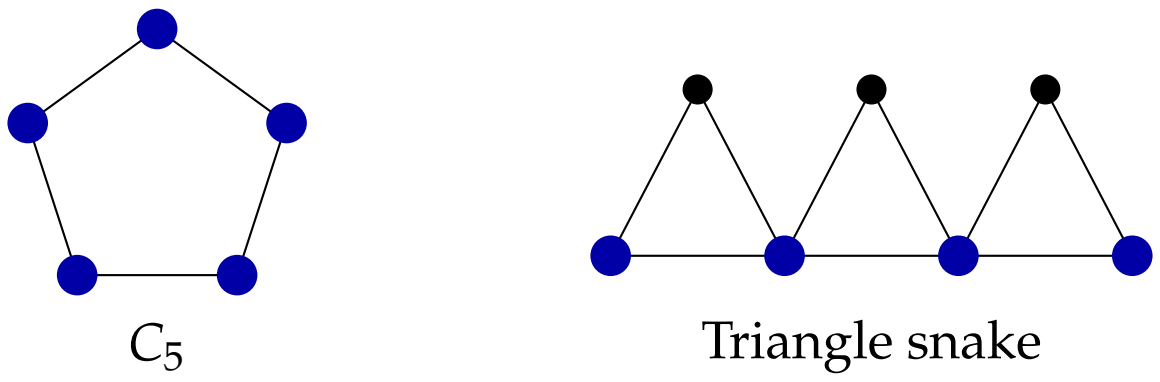

\begin{theorem}[Pendant-deletion obstruction]\label{uni:thm:pendantdeletion}
Let $G$ be a connected uniformly prime graph of order $n\ge3$.
There is a pendant vertex $v$ with neighbor $u$ such that $G-v$
admits an ordinary prime labeling by $1,\ldots,n-1$ in which
$u$ has label $1$.
\end{theorem}
\begin{proof}
Let $a$ be a positive multiple of $\operatorname{lcm}(2,\ldots,n-1)$
and take an $a$-prime labeling $f$ of $G$. By
Lemma~\ref{uni:lem:forcedendpoint}, the vertex $v$ labeled $a$ is
pendant and its neighbor $u$ has label $a+1$. For $w\ne v$, put
$g(w)=f(w)-a$. This is a bijection onto $\{1,\ldots,n-1\}$,
and $g(u)=1$. If $xy\in E(G-v)$, write $f(x)=a+i$ and
$f(y)=a+j$, with $1\le i<j\le n-1$. Since $j-i$ divides $a$,
\[
\gcd(i,j)=\gcd(i,j-i)=\gcd(a+i,j-i)
=\gcd(a+i,a+j)=1.
\]
Thus $g$ is an ordinary prime labeling of $G-v$.
\end{proof}
\begin{corollary}[A numerical edge obstruction]\label{uni:cor:edgebound}
If $G$ is a uniformly prime graph of order $n\ge2$, then
\[
 |E(G)|\le 1+\sum_{j=2}^{n-1}\varphi(j),
\]
where $\varphi$ is Euler's totient function.
\end{corollary}
\begin{proof}
Take a starting label divisible by $2,\ldots,n-1$.
In the resulting interval coprimality graph, the label at offset
zero is adjacent only to the label at offset one. For offsets
$1\le i<j\le n-1$, the corresponding labels are coprime exactly
when $\gcd(i,j)=1$. There are $\varphi(j)$ such smaller positive
offsets for each $j\ge2$. Hence the interval coprimality graph
has exactly $1+\sum_{j=2}^{n-1}\varphi(j)$ edges, and every
uniformly prime graph is isomorphic to a spanning subgraph of it.
\end{proof}

\begin{definition}[Canonical interval template]\label{def:canonical-template}
For $n\ge3$, the canonical coprimality graph $\mathcal Q_n$ has vertex set $\{0,1,\ldots,n-1\}$ and edge set
\[
 \{01\}\cup\{ij:1\le i<j\le n-1,\ \gcd(i,j)=1\}.
\]
It is the interval coprimality graph for every start divisible by all primes less than $n$.
\end{definition}

\begin{theorem}[Canonical coprimality template and degree-sequence obstruction]
\label{uni:thm:canonicaltemplate}
Let $n\ge3$ and let $\mathcal Q_n$ be the graph on $\{0,1,\ldots,n-1\}$
whose edges are $01$ and all pairs $ij$ with
$1\le i<j\le n-1$ and $\gcd(i,j)=1$.
If $G$ is uniformly prime of order $n$, then $G$ is isomorphic to a
spanning subgraph of $\mathcal Q_n$.
In particular, let $d_1\ge\cdots\ge d_n$ be the degrees of $G$ in
nonincreasing order, and let $D_1\ge\cdots\ge D_n$ be the degrees of
$\mathcal Q_n$ in nonincreasing order. Then
\[
 d_j\le D_j\qquad(1\le j\le n).
\]
The degrees of $\mathcal Q_n$ can be computed explicitly as
\[
 \begin{aligned}
 \deg_{\mathcal Q_n}(0)&=1,\qquad \deg_{\mathcal Q_n}(1)=n-1,\\
 \deg_{\mathcal Q_n}(i)&=\#\{1\le j\le n-1:\gcd(i,j)=1\}
 \quad(2\le i\le n-1).
 \end{aligned}
\]
\end{theorem}
\begin{proof}
Choose $a$ divisible by $2,\ldots,n-1$. For $1\le i<j\le n-1$,
\[
 \gcd(a+i,a+j)=\gcd(a+i,j-i)=\gcd(i,j-i)=\gcd(i,j),
\]
because $j-i$ divides $a$. Also $a$ is coprime among the interval
labels only to $a+1$. Hence the interval coprimality graph is exactly
$\mathcal Q_n$ after subtracting $a$ from each label. Any $a$-prime labeling
embeds $G$ as a spanning subgraph of $\mathcal Q_n$.
For any spanning subgraph, the degree of each vertex is bounded by
its degree in the supergraph. Sorting both degree lists in
nonincreasing order preserves these coordinatewise inequalities.
The displayed formulas follow directly from the definition of $\mathcal Q_n$.
\end{proof}
\begin{remark}
The template condition is necessary, not sufficient, for uniform
primality. It gives a finite degree-sequence test that can reject
candidate graphs without searching for labelings over every starting
interval.
\end{remark}

\begin{figure}[!htbp]
\centering
\begin{tikzpicture}[x=1cm,y=1cm,font=\small,dot/.style={circle,fill=black,inner sep=2pt},core/.style={circle,fill=blue!65!black,inner sep=2.7pt},leaf/.style={circle,fill=black!65,inner sep=1.8pt},term/.style={circle,fill=teal!70!black,inner sep=2.8pt},num/.style={circle,draw,fill=white,inner sep=1.5pt,minimum size=5.5mm},numblue/.style={num,draw=blue!70!black,fill=blue!9},numred/.style={num,draw=red!65!black,fill=red!8},boxnode/.style={rectangle,rounded corners=2pt,draw,fill=white,inner sep=3pt},blue/.style={blue!65!black,semithick},light/.style={black!60},red/.style={red!65!black,semithick}]
\coordinate (q0) at (-2.700,0.000);
\coordinate (q1) at (-1.400,0.000);
\coordinate (q2) at (0.000,1.250);
\coordinate (q3) at (1.450,0.800);
\coordinate (q4) at (1.450,-0.800);
\coordinate (q5) at (0.000,-1.250);
\coordinate (q6) at (2.800,0.300);
\draw (q0)--(q1);
\draw[blue] (q1)--(q2);
\draw[blue] (q1)--(q3);
\draw (q1)--(q4);
\draw[blue] (q1)--(q5);
\draw (q1)--(q6);
\draw[blue] (q2)--(q3);
\draw[blue] (q2)--(q5);
\draw (q3)--(q4);
\draw[blue] (q3)--(q5);
\draw (q4)--(q5);
\draw (q5)--(q6);
\node[num] at (q0) {0};
\node[numblue] at (q1) {1};
\node[numblue] at (q2) {2};
\node[numblue] at (q3) {3};
\node[num] at (q4) {4};
\node[numblue] at (q5) {5};
\node[num] at (q6) {6};
\end{tikzpicture}
\caption[The canonical coprimality graph $\mathcal Q_7$]{The canonical template $\mathcal Q_7$. Vertex $0$ has only neighbor $1$; vertices $1,2,3,5$ form a clique (blue). Labels are offsets.}
\label{fig:canonical-q7}
\end{figure}
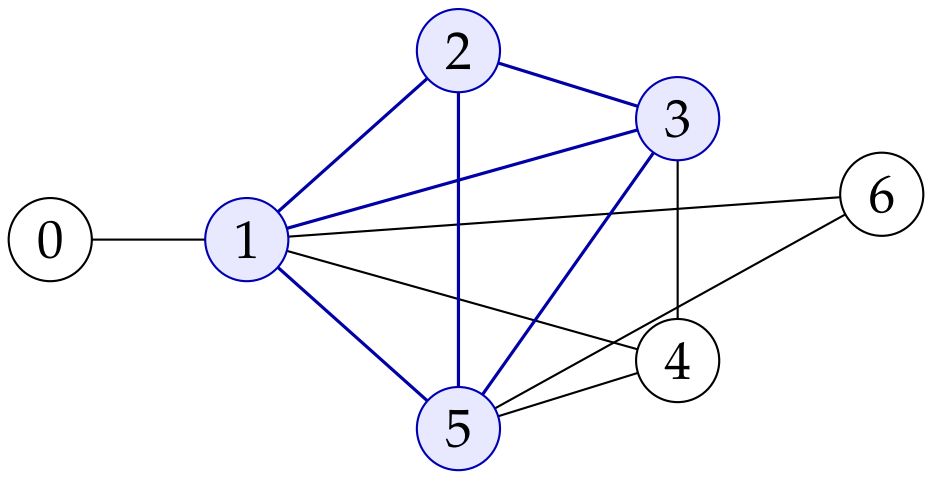

\begin{corollary}[Necessary prime-divisor independent-set conditions]
\label{uni:thm:prime-divisor-sets}
Every connected uniformly prime graph of order $n\ge3$ satisfies the simultaneous prime-divisor independent-set conditions of Theorem~\ref{uni:thm:independent-template-equivalence}.
\end{corollary}
\begin{proof}
The canonical embedding theorem (Theorem~\ref{uni:thm:canonicaltemplate}) gives a spanning embedding into $\mathcal Q_n$; apply the forward implication of Theorem~\ref{uni:thm:independent-template-equivalence}.
\end{proof}
\begin{remark}
The independent sets in this theorem must exist \emph{simultaneously}.
Checking their cardinalities one prime at a time is weaker and does
not establish the intersection identities. The theorem is a
necessary consequence of the canonical template, not a
sufficient characterization of uniform primality.
\end{remark}

\begin{theorem}[Exact independent-set characterization of the canonical template]
\label{uni:thm:independent-template-equivalence}
Let $G$ be a connected graph of order $n\ge3$, and put
$\mathcal P=\{p:p\le n-1,\ p\text{ prime}\}$.
Then $G$ is isomorphic to a spanning subgraph of $\mathcal Q_n$ if and only if
there are a pendant vertex $v$, its neighbor $u$, and independent sets
$I_p$ ($p\in\mathcal P$) such that
\begin{enumerate}
\item $v\in I_p$ and $u\notin I_p$ for every $p\in\mathcal P$;
\item for each nonempty $S\subseteq\mathcal P$,
\[
\left|\bigcap_{p\in S}I_p\right|
=1+\left\lfloor\frac{n-1}{\prod_{p\in S}p}\right\rfloor;
\]
\item $\bigcup_{p\in\mathcal P}I_p=V(G)\setminus\{u\}$.
\end{enumerate}
\end{theorem}
\begin{proof}
For the forward implication, fix a spanning embedding into $\mathcal Q_n$.
Let $v,u$ be the preimages of offsets $0,1$. Connectedness forces
the edge incident with offset zero. For each prime $p<n$, take
$I_p$ to be the preimage of multiples of $p$ in $0,\ldots,n-1$.
These offsets are independent; intersections consist precisely of
multiples of the product of the corresponding distinct primes,
including zero. Every offset other than one belongs to at least one
such set (zero belongs to all). This proves the conditions without
assuming uniform primality.

For the converse, put $W=V(G)\setminus\{u,v\}$ and
$J_p=I_p\setminus\{v\}$.  For every nonempty
$S\subseteq\mathcal P$, the hypotheses give
\[
\left|\bigcap_{p\in S}J_p\right|
=\left\lfloor\frac{n-1}{\prod_{p\in S}p}\right\rfloor.
\]
For $S=\varnothing$, both the set $W$ and the set of integers
$\{2,\ldots,n-1\}$ have size $n-2$.  The union condition says
that each vertex of $W$ belongs to at least one $J_p$.

Associate to each $w\in W$ its membership set
$\sigma(w)=\{p\in\mathcal P:w\in J_p\}$, and to each integer
$2\le i\le n-1$ its set of prime divisors
$\rho(i)=\{p\in\mathcal P:p\mid i\}$.
For every $S\subseteq\mathcal P$, the number of $w$ with
$S\subseteq\sigma(w)$ equals the number of $i$ with
$S\subseteq\rho(i)$: this is the displayed formula when
$S\ne\varnothing$, and the equality $n-2=n-2$ when
$S=\varnothing$.  Inclusion--exclusion on the Boolean lattice
therefore gives, for every $S\subseteq\mathcal P$,
\[
\#\{w\in W:\sigma(w)=S\}
=\#\{2\le i\le n-1:\rho(i)=S\}.
\]
Choose a bijection $f:W\to\{2,\ldots,n-1\}$ matching these
membership sets, and extend it by $f(v)=0$ and $f(u)=1$.
If $xy\in E(G)$ with $x,y\in W$, then
$\sigma(x)\cap\sigma(y)=\varnothing$, since every $I_p$
is independent.  Hence $f(x)$ and $f(y)$ have no common prime
divisor and are adjacent in $\mathcal Q_n$.  The only edge incident with
$v$ is $vu$, which maps to $01$; every edge incident with $u$
maps to an edge incident with offset $1$.  Thus $f$ embeds $G$
as a spanning subgraph of $\mathcal Q_n$.
\end{proof}
\begin{remark}
This equivalence characterizes the single canonical-template
obstruction.  It does not characterize uniform primality, which
requires embeddings into the coprimality graphs of every starting
interval.  The intersection identities may be checked by finite
set-system methods without explicitly assigning integer labels.
\end{remark}

\begin{theorem}[Prime-divisor set-system criterion for uniform primality]
\label{uni:thm:all-residue-set-systems}
Let $G$ be a graph of order $n\ge 3$, let
$\mathbb P_{<n}=\{p<n:p\text{ prime}\}$, and put
$\Pi_{<n}=\prod_{p\in\mathbb P_{<n}}p$.
Then $G$ is uniformly prime if and only if, for each
$a\in\{1,\ldots,\Pi_{<n}\}$, there exist independent sets
$J_p^{(a)}\subseteq V(G)$, one for each $p\in\mathbb P_{<n}$,
with the following simultaneous intersection counts:
for every $S\subseteq\mathbb P_{<n}$,
\[
\left|\bigcap_{p\in S}J_p^{(a)}\right|
=\left\lfloor\frac{a+n-1}{d_S}\right\rfloor
 -\left\lfloor\frac{a-1}{d_S}\right\rfloor,
\qquad d_S=\prod_{p\in S}p,
\]
where $d_\varnothing=1$ and the intersection for
$S=\varnothing$ is $V(G)$.
\end{theorem}
\begin{proof}
Suppose first that $G$ has an $a$-prime labeling $f$.
Set $J_p^{(a)}=\{v:p\mid f(v)\}$.
Every $J_p^{(a)}$ is independent, and the intersection
counts are exactly the numbers of multiples of $d_S$
in the interval $[a,a+n-1]$.

Conversely, suppose the independent sets exist for a fixed $a$.
For each vertex $v$ record its membership pattern
$\sigma(v)=\{p\in\mathbb P_{<n}:v\in J_p^{(a)}\}$.
For each label $b\in[a,a+n-1]$ record
$\rho(b)=\{p\in\mathbb P_{<n}:p\mid b\}$.
The intersection formulas say that for every
$S\subseteq\mathbb P_{<n}$ the numbers of vertices with
$S\subseteq\sigma(v)$ and labels with $S\subseteq\rho(b)$
coincide. By inclusion--exclusion, the numbers with each
\emph{exact} membership pattern also coincide.
Thus there is a bijection $f:V(G)\to[a,a+n-1]$ with
$\sigma(v)=\rho(f(v))$ for all $v$.
If $uv$ is an edge and $\gcd(f(u),f(v))>1$, a prime
$p$ divides both labels. Since
$0<|f(u)-f(v)|<n$, necessarily $p<n$.
Then $u,v\in J_p^{(a)}$, contradicting independence.
Hence $f$ is an $a$-prime labeling.

Finally, the coprimality graph on $n$ consecutive labels
has period $\Pi_{<n}$: any common prime divisor of two distinct
labels divides their difference, which is less than $n$.
Consequently the existence of labelings for the listed
$\Pi_{<n}$ starting values implies existence for every
positive starting value.
\end{proof}
\begin{remark}
The theorem is an exact finite characterization, not an
independent sufficient construction for a new graph family.
It generalizes the canonical-template set system by allowing
all starting residues. The independent sets may depend on $a$;
requiring one fixed family to work for every residue would be
a different, stronger assertion.
\end{remark}

\begin{theorem}[Clique and chromatic-number obstructions]
\label{uni:thm:chromaticprimebound}
Let $G$ be a uniformly prime graph of order $n\ge3$, and let
$\pi(x)$ denote the number of primes not exceeding $x$. Then
\[
  \omega(G)\le \chi(G)\le 1+\pi(n-1).
\]
Moreover, the canonical coprimality template $\mathcal Q_n$ satisfies
\[
  \omega(\mathcal Q_n)=\chi(\mathcal Q_n)=1+\pi(n-1).
\]
\end{theorem}
\begin{proof}
By Theorem~\ref{uni:thm:canonicaltemplate}, $G$ embeds as a
spanning subgraph of $\mathcal Q_n$. For each offset $i\in\{2,\ldots,n-1\}$,
choose its least prime divisor $p(i)$. Color $i$ by $p(i)$, give
vertex $1$ a new color, and color vertex $0$ with the color of the
prime $2$. (Since $n\ge3$, this color exists.) Distinct vertices
$i,j\ge2$ of the same color have a common prime divisor and hence
are not adjacent in $\mathcal Q_n$. The only neighbor of $0$ is $1$, which
has its own color. This is a proper coloring of $\mathcal Q_n$ with
$1+\pi(n-1)$ colors.
Conversely, the set consisting of vertex $1$ and all offsets that
are prime numbers at most $n-1$ is a clique in $\mathcal Q_n$ of size
$1+\pi(n-1)$. Therefore both the clique number and chromatic
number of $\mathcal Q_n$ equal this value. The claimed inequalities for $G$
follow from its spanning-subgraph embedding.
\end{proof}

\begin{theorem}[Clique coronas with pendant vertices]
\label{uni:thm:clique-corona-obstruction}
For every integer $r\ge 8$, the corona $K_r\circ K_1$, obtained by
attaching one pendant vertex to each vertex of $K_r$, is not
uniformly prime. Nevertheless it has minimum degree $1$ and
independence number equal to half its order.
\end{theorem}
\begin{proof}
Write $G_r=K_r\circ K_1$. It has $2r$ vertices and minimum
degree $1$. Its $r$ pendant vertices form an independent set.
Moreover, the $r$ vertex-disjoint edges joining each clique vertex
to its pendant neighbor show that every independent set has size
at most $r$. Hence $\alpha(G_r)=r$.

The clique on the original vertices gives $\chi(G_r)\ge r$; coloring each leaf differently from its neighbor gives equality. For $r\ge8$, the list of odd
integers $3,5,\ldots,2r-1$ has $r-1$ members, of which at least
$9$ and $15$ are composite. Therefore
\[
\pi(2r-1)\le 1+(r-1)-2=r-2.
\]
If $G_r$ were uniformly prime, the chromatic-number obstruction
would imply
\[
r=\chi(G_r)\le1+\pi(2r-1)\le r-1,
\]
a contradiction.
\end{proof}
\begin{remark}
The family $K_r\circ K_1$ demonstrates that the minimum-degree
and independence-number necessary conditions can both hold with
equality in the latter, while uniform primality fails. The
obstruction follows from the previously established chromatic
bound and requires no finite arithmetic certificates.
\end{remark}

\begin{figure}[!htbp]
\centering
\begin{tikzpicture}[x=1cm,y=1cm,font=\small,dot/.style={circle,fill=black,inner sep=2pt},core/.style={circle,fill=blue!65!black,inner sep=2.7pt},leaf/.style={circle,fill=black!65,inner sep=1.8pt},term/.style={circle,fill=teal!70!black,inner sep=2.8pt},num/.style={circle,draw,fill=white,inner sep=1.5pt,minimum size=5.5mm},numblue/.style={num,draw=blue!70!black,fill=blue!9},numred/.style={num,draw=red!65!black,fill=red!8},boxnode/.style={rectangle,rounded corners=2pt,draw,fill=white,inner sep=3pt},blue/.style={blue!65!black,semithick},light/.style={black!60},red/.style={red!65!black,semithick}]
\coordinate (c0) at (0.000,1.450);
\coordinate (c1) at (-1.025,1.025);
\coordinate (c2) at (-1.450,0.000);
\coordinate (c3) at (-1.025,-1.025);
\coordinate (c4) at (-0.000,-1.450);
\coordinate (c5) at (1.025,-1.025);
\coordinate (c6) at (1.450,-0.000);
\coordinate (c7) at (1.025,1.025);
\coordinate (l0) at (0.000,2.204);
\coordinate (l1) at (-1.558,1.558);
\coordinate (l2) at (-2.204,0.000);
\coordinate (l3) at (-1.558,-1.558);
\coordinate (l4) at (-0.000,-2.204);
\coordinate (l5) at (1.558,-1.558);
\coordinate (l6) at (2.204,-0.000);
\coordinate (l7) at (1.558,1.558);
\draw[blue] (c0)--(c1);
\draw[blue] (c0)--(c2);
\draw[blue] (c0)--(c3);
\draw[blue] (c0)--(c4);
\draw[blue] (c0)--(c5);
\draw[blue] (c0)--(c6);
\draw[blue] (c0)--(c7);
\draw[blue] (c1)--(c2);
\draw[blue] (c1)--(c3);
\draw[blue] (c1)--(c4);
\draw[blue] (c1)--(c5);
\draw[blue] (c1)--(c6);
\draw[blue] (c1)--(c7);
\draw[blue] (c2)--(c3);
\draw[blue] (c2)--(c4);
\draw[blue] (c2)--(c5);
\draw[blue] (c2)--(c6);
\draw[blue] (c2)--(c7);
\draw[blue] (c3)--(c4);
\draw[blue] (c3)--(c5);
\draw[blue] (c3)--(c6);
\draw[blue] (c3)--(c7);
\draw[blue] (c4)--(c5);
\draw[blue] (c4)--(c6);
\draw[blue] (c4)--(c7);
\draw[blue] (c5)--(c6);
\draw[blue] (c5)--(c7);
\draw[blue] (c6)--(c7);
\draw (c0)--(l0);
\draw (c1)--(l1);
\draw (c2)--(l2);
\draw (c3)--(l3);
\draw (c4)--(l4);
\draw (c5)--(l5);
\draw (c6)--(l6);
\draw (c7)--(l7);
\node[core] at (c0) {};
\node[core] at (c1) {};
\node[core] at (c2) {};
\node[core] at (c3) {};
\node[core] at (c4) {};
\node[core] at (c5) {};
\node[core] at (c6) {};
\node[core] at (c7) {};
\node[leaf] at (l0) {};
\node[leaf] at (l1) {};
\node[leaf] at (l2) {};
\node[leaf] at (l3) {};
\node[leaf] at (l4) {};
\node[leaf] at (l5) {};
\node[leaf] at (l6) {};
\node[leaf] at (l7) {};
\end{tikzpicture}
\caption[The clique corona $K_8\circ K_1$]{The graph $K_8\circ K_1$ has eight clique vertices (blue) and eight pendant leaves. It satisfies the degree and independence conditions but fails the chromatic obstruction.}
\label{fig:clique-corona}
\end{figure}
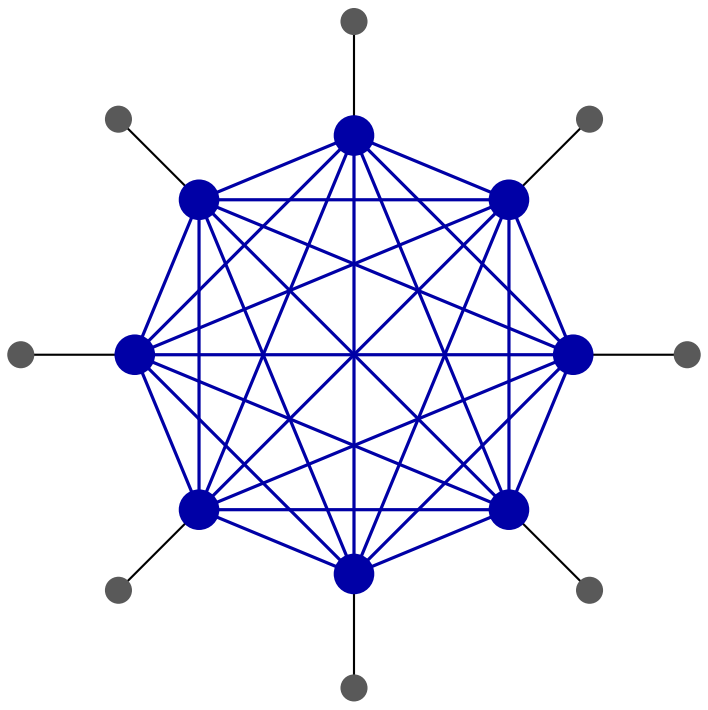

\begin{theorem}[Forced-neighbor deletion obstruction]
\label{uni:thm:forcedneighbordeletion}
Let $G$ be a connected uniformly prime graph of order $n\ge3$.
There are adjacent vertices $v,u$ such that $v$ is pendant and
$G-\{v,u\}$ is isomorphic to a spanning subgraph of the graph $R_n$
on $\{2,\ldots,n-1\}$, in which distinct $i,j$ are adjacent exactly
when $\gcd(i,j)=1$. In particular, if $G$ has a unique pendant vertex
$v$ with neighbor $u$, then this necessary condition holds for that
specific pair.
\end{theorem}
\begin{proof}
Take the starting label $a=\operatorname{lcm}(2,\ldots,n-1)$.
By the forced-endpoint lemma, the vertex labeled $a$ is pendant and
its neighbor receives $a+1$. Delete these two vertices from the
canonical-template embedding. The remaining labels have offsets
$2,\ldots,n-1$, and their coprimality graph is precisely $R_n$.
\end{proof}

\begin{corollary}[Clique obstruction after forced deletion]
\label{uni:cor:forcedclique}
Let $G$ be a connected uniformly prime graph of order $n\ge3$.
There is a pendant vertex $v$ with neighbor $u$ such that
\[
 \chi\bigl(G-\{u,v\}\bigr)\le\pi(n-1).
\]
In particular, if $G$ has a unique pendant vertex, the inequality
must hold for deletion of that vertex and its neighbor.
\end{corollary}
\begin{proof}
By the forced-neighbor deletion theorem, $G-\{u,v\}$ embeds
as a spanning subgraph of $R_n$. For each offset $i\ge2$,
color $i$ by its least prime divisor. Vertices receiving the
same color are nonadjacent, and there are at most $\pi(n-1)$
colors.
\end{proof}

\begin{theorem}[Common-neighbor obstruction after forced deletion]
\label{uni:thm:commonneighbors}
Let $G$ be a connected uniformly prime graph of order $n\ge5$.
There exist a pendant vertex $v$ and its neighbor $u$ such that,
for every two distinct vertices $x,y$ of $G-\{u,v\}$,
\[
 |N_{G-\{u,v\}}(x)\cap N_{G-\{u,v\}}(y)|\le M_n,
\]
where the explicit arithmetic constant is
\[
 M_n=\max_{2\le i<j\le n-1}
 \sum_{\substack{2\le k\le n-1\\k\ne i,j}}
 \mathbf 1_{\gcd(i,k)=1}\mathbf 1_{\gcd(j,k)=1}.
\]
In particular, if $G$ has a unique pendant vertex $v$ with
neighbor $u$, and $G-\{u,v\}$ contains $K_{2,M_n+1}$ as a
(not necessarily induced) subgraph, then $G$ is not uniformly
prime.
\end{theorem}
\begin{proof}
The forced-neighbor deletion theorem gives a spanning-subgraph
embedding of $G-\{u,v\}$ into $R_n$. Under such an embedding,
the common neighbors of any two vertices inject into the
common neighbors of their two images in $R_n$. The displayed
sum counts exactly those common neighbors, so it is at most
$M_n$. The two vertices in the size-two part of
$K_{2,M_n+1}$ have $M_n+1$ common neighbors, giving the
contradiction in the final assertion.
\end{proof}
\begin{proposition}[Sharpness and limitation of the common-neighbor bound]
\label{uni:prop:commonneighbor-vacuity}
If the interval $((n-1)/2,n-1]$ contains two distinct primes, then
\[
 M_n=n-4.
\]
Consequently, in these orders the common-neighbor inequality in
Theorem~\ref{uni:thm:commonneighbors} is automatic for every graph
on $n-2$ vertices, and cannot exclude any graph.
\end{proposition}
\begin{proof}
Let $p$ and $q$ be distinct primes in the indicated interval.
Every integer $k\in\{2,\ldots,n-1\}\setminus\{p,q\}$ is coprime
to both $p$ and $q$: a nontrivial multiple of either prime would
be at least twice that prime, hence greater than $n-1$.
Thus $p,q$ have $n-4$ common neighbors in $R_n$. No two
vertices of the $(n-2)$-vertex graph $R_n$ can have more
than $n-4$ common neighbors.
\end{proof}
\begin{remark}
The common-neighbor obstruction is therefore primarily useful
at exceptional small orders. Enumerate all $2\le i<j\le n-1$, count the integers $2\le k\le n-1$ different from $i,j$ with $\gcd(k,i)=\gcd(k,j)=1$, and maximize. This gives
\[
\begin{array}{c|rrrrrrrr}
n&5&6&7&8&9&10&11&12\\ \hline
M_n&1&2&2&4&5&6&6&8
\end{array}
\]
In particular, $M_7=2$ rules out the seven-vertex example below,
although its degree sequence passes the coordinatewise bound.
A more discriminating obstruction for larger orders must retain
additional information, such as the allowed locations of several
vertices simultaneously, rather than only the maximum codegree.
\end{remark}

\begin{example}[A degree-sequence test that does not detect the obstruction]
\label{uni:ex:sevenvertexobstruction}
Let $G$ have vertex set $\{x_1,x_2,x_3,y_1,y_2,z,w\}$ and edge set
\[
 \{x_i y_j:1\le i\le3,\ 1\le j\le2\}
 \cup\{y_2z,zw\}.
\]
Thus $G$ is obtained from $K_{3,2}$ by attaching a path of length
$2$ at $y_2$. It is connected, has a unique pendant vertex $w$,
and has degree sequence $(4,3,2,2,2,2,1)$ and independence number
$4$. The canonical graph $\mathcal Q_7$ has degree sequence
$(6,5,4,3,3,2,1)$, so $G$ passes the minimum-degree,
independence-number, and coordinatewise degree-sequence tests.
Nevertheless $G$ is not uniformly prime.

Indeed, the forced-neighbor deletion theorem would send $w$ to
$0$ and $z$ to $1$. The remaining five vertices induce $K_{3,2}$,
which would have to embed into $R_7$ on $\{2,3,4,5,6\}$.
But the edge set of $R_7$ is
\[
 \{23,25,34,35,45,56\}.
\]
Every pair of vertices of $R_7$ has at most two common neighbors,
whereas the two vertices in the size-two part of $K_{3,2}$ have
three common neighbors. Hence no such embedding exists.
\end{example}

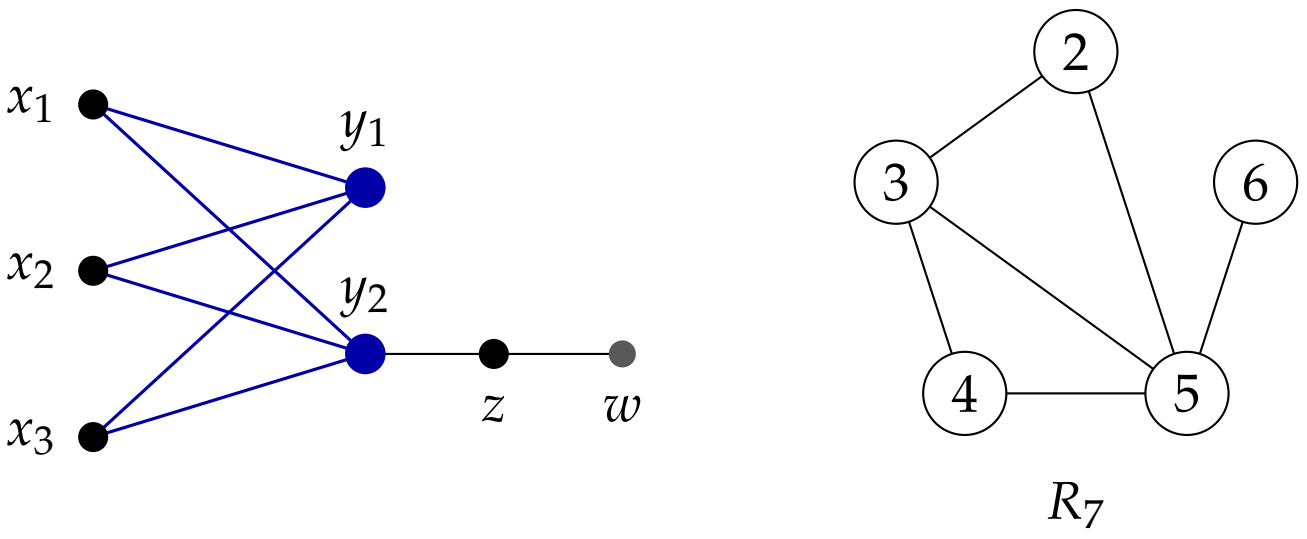
\begin{figure}[!htbp]
\centering
\begin{tikzpicture}[x=1cm,y=1cm,font=\small,dot/.style={circle,fill=black,inner sep=2pt},core/.style={circle,fill=blue!65!black,inner sep=2.7pt},leaf/.style={circle,fill=black!65,inner sep=1.8pt},term/.style={circle,fill=teal!70!black,inner sep=2.8pt},num/.style={circle,draw,fill=white,inner sep=1.5pt,minimum size=5.5mm},numblue/.style={num,draw=blue!70!black,fill=blue!9},numred/.style={num,draw=red!65!black,fill=red!8},boxnode/.style={rectangle,rounded corners=2pt,draw,fill=white,inner sep=3pt},blue/.style={blue!65!black,semithick},light/.style={black!60},red/.style={red!65!black,semithick}]
\coordinate (x0) at (0.000,1.300);
\coordinate (x1) at (0.000,0.200);
\coordinate (x2) at (0.000,-0.900);
\coordinate (y0) at (1.800,0.750);
\coordinate (y1) at (1.800,-0.350);
\coordinate (z) at (2.650,-0.350);
\coordinate (w) at (3.500,-0.350);
\coordinate (r0) at (6.500,1.650);
\coordinate (r1) at (5.311,0.786);
\coordinate (r2) at (5.765,-0.611);
\coordinate (r3) at (7.235,-0.611);
\coordinate (r4) at (7.689,0.786);
\draw[blue] (x0)--(y0);
\draw[blue] (x0)--(y1);
\draw[blue] (x1)--(y0);
\draw[blue] (x1)--(y1);
\draw[blue] (x2)--(y0);
\draw[blue] (x2)--(y1);
\draw (y1)--(z);
\draw (z)--(w);
\draw (r0)--(r1);
\draw (r0)--(r3);
\draw (r1)--(r2);
\draw (r1)--(r3);
\draw (r2)--(r3);
\draw (r3)--(r4);
\node[dot] at (x0) {};
\node[left=3pt] at (x0) {$x_1$};
\node[dot] at (x1) {};
\node[left=3pt] at (x1) {$x_2$};
\node[dot] at (x2) {};
\node[left=3pt] at (x2) {$x_3$};
\node[core] at (y0) {};
\node[above=3pt] at (y0) {$y_1$};
\node[core] at (y1) {};
\node[above=3pt] at (y1) {$y_2$};
\node[dot] at (z) {};
\node[below=4pt] at (z) {$z$};
\node[leaf] at (w) {};
\node[below=4pt] at (w) {$w$};
\node[num] at (r0) {2};
\node[num] at (r1) {3};
\node[num] at (r2) {4};
\node[num] at (r3) {5};
\node[num] at (r4) {6};
\node at (6.500,-1.350) {$R_7$};
\end{tikzpicture}
\caption[The seven-vertex obstruction and $R_7$]{The seven-vertex obstruction (left) and the forced-deletion graph $R_7$ (right). The three common neighbors of $y_1,y_2$ cannot be mapped to any pair with three common neighbors in $R_7$.}
\label{fig:seven-vertex-obstruction}
\end{figure}

The usual parity obstruction for $k$-prime graphs~\cite{cat:AbughneimAbughazaleh2024} gives the following uniform version.
\begin{theorem}[Independence obstruction]\label{uni:thm:alpha}
If $G$ is uniformly prime of order $n$, then $\alpha(G)\ge\lceil n/2\rceil$.
\end{theorem}
\begin{proof}
Choose an even starting label $a$. The interval contains $\lceil n/2\rceil$ even integers when $n$ is odd, and $n/2$ when $n$ is even. Vertices assigned even labels must be pairwise nonadjacent.
\end{proof}
The complement of a maximum independent set is a minimum vertex cover. The quantitative implication for induced augmentation is Theorem~\ref{thm:cover-sensitive-extension}: its host-order bound is $O(n+(n-\alpha(G))^2(\log(n-\alpha(G)+2))^2)$. Thus a large independent set is useful not only as an obstruction to uniform primality, but also in constructing smaller extensions of a prescribed graph.

\section{A canonical-template obstruction that is not sufficient}\label{nav:sec:canonical}
Abughneim and Abughazaleh~\cite[Theorems 2.17--2.18 and Corollary 2.19]{cat:AbughneimAbughazaleh2024} classify the order-six prescribed-interval maximal hosts. In particular, their classification can be used to decide the labelability assertions for the following example. The point here is that the simultaneous necessary conditions of minimum degree, independence and canonical-template containment do not suffice, and that the failure has a structural deletion-profile certificate.

\begin{proposition}\label{uni:prop:canonical-not-sufficient}
There exists a connected graph of order six satisfying the minimum-degree,
independence-number, and canonical-template embedding necessary conditions
which is nevertheless not uniformly prime.
\end{proposition}
\begin{proof}
Let $G$ have vertex set $\{0,1,2,3,4,5\}$ and edge set
\[
\{04,05,12,13,14,23,24\}.
\]
It is connected, its unique pendant vertex is $5$, and
$\alpha(G)=3=\lceil 6/2\rceil$.
The assignment
\[
(0,1,2,3,4,5)\longmapsto(61,65,63,62,64,60)
\]
is a spanning-subgraph embedding into the interval coprimality graph
on $\{60,61,62,63,64,65\}$. Since $60$ is divisible by
$2,3,4,5$, this interval graph is $\mathcal Q_6$ under translation.

However, there is no $10$-prime labeling of $G$. This can be
certified by examining the $6!=720$ bijections to
$\{10,11,12,13,14,15\}$ and checking the seven edge gcds.
The following complete exact verifier records both assertions:
\begin{verbatim}
from itertools import permutations
from math import gcd
E = [(0,4),(0,5),(1,2),(1,3),(1,4),(2,3),(2,4)]
def solutions(a):
    return [p for p in permutations(range(a,a+6))
            if all(gcd(p[u],p[v]) == 1 for u,v in E)]
assert solutions(10) == []
assert (61,65,63,62,64,60) in solutions(60)
\end{verbatim}
Therefore $G$ embeds into $\mathcal Q_6$ but is not uniformly prime.
\end{proof}

\begin{figure}[!htbp]
\centering
\begin{tikzpicture}[x=1cm,y=1cm,font=\small,dot/.style={circle,fill=black,inner sep=2pt},core/.style={circle,fill=blue!65!black,inner sep=2.7pt},leaf/.style={circle,fill=black!65,inner sep=1.8pt},term/.style={circle,fill=teal!70!black,inner sep=2.8pt},num/.style={circle,draw,fill=white,inner sep=1.5pt,minimum size=5.5mm},numblue/.style={num,draw=blue!70!black,fill=blue!9},numred/.style={num,draw=red!65!black,fill=red!8},boxnode/.style={rectangle,rounded corners=2pt,draw,fill=white,inner sep=3pt},blue/.style={blue!65!black,semithick},light/.style={black!60},red/.style={red!65!black,semithick}]
\coordinate (g1) at (-0.700,0.650);
\coordinate (g2) at (0.700,0.650);
\coordinate (g3) at (0.000,1.800);
\coordinate (g4) at (0.000,-0.500);
\coordinate (g0) at (1.200,-0.500);
\coordinate (g5) at (2.400,-0.500);
\draw (g0)--(g4);
\draw (g0)--(g5);
\draw[blue] (g1)--(g2);
\draw[blue] (g1)--(g3);
\draw[blue] (g1)--(g4);
\draw[blue] (g2)--(g3);
\draw[blue] (g2)--(g4);
\node[numblue] at (g1) {1};
\node[numblue] at (g2) {2};
\node[num] at (g3) {3};
\node[num] at (g4) {4};
\node[num] at (g0) {0};
\node[num] at (g5) {5};
\end{tikzpicture}
\caption[The six-vertex canonical-template counterexample]{The graph from Proposition~\ref{uni:prop:canonical-not-sufficient}. The blue triangles share edge $12$. Removing vertices $1,2$ leaves the two edges of the pendant path.}
\label{fig:six-vertex-obstruction}
\end{figure}
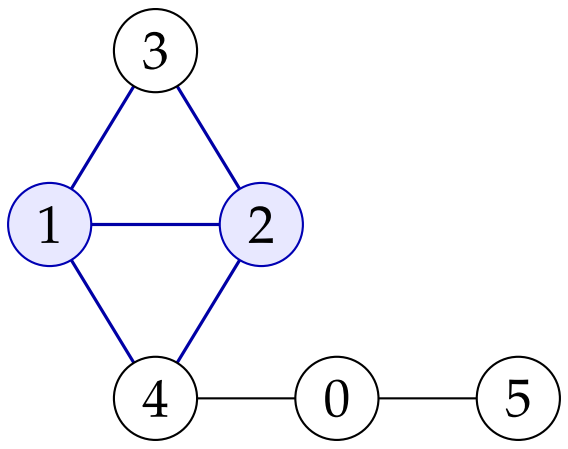

This example shows that the canonical-template and prime-divisor
independent-set conditions for a single starting residue, even when
combined with the elementary numerical obstructions, do not imply
uniform primality. The all-residue criterion is essential.

\section{Edge-deletion profiles of interval coprimality graphs}\label{nav:sec:deletion}
\begin{definition}[Edge-deletion profile]\label{def:edge-deletion}
For a graph $F$ of order $n$ and $0\le k<n$, define
\[
\operatorname{ed}_k(F)=\min\{|E(F-S)|:S\subseteq V(F),\ |S|=k\}.
\]
\end{definition}
Use $H_{a,n}$ in the offset convention of Definition~\ref{def:interval-graph}, corresponding to the label interval
$\{a,a+1,\ldots,a+n-1\}$.
\begin{theorem}[Edge-deletion profile obstruction]
\label{uni:thm:edge-deletion-profile}
If $G$ is uniformly prime of order $n$, then
\[
\operatorname{ed}_k(G)\le \min_{1\le a\le \Pi_{<n}}\operatorname{ed}_k(H_{a,n})
\qquad(0\le k<n),
\]
where $\Pi_{<n}=\prod_{p<n,\ p\text{ prime}}p$.
\end{theorem}
\begin{proof}
Fix $a$. An $a$-prime labeling identifies $G$ with a spanning
subgraph of $H_{a,n}$. Choose a $k$-element vertex set $S$ of
$H_{a,n}$ for which $|E(H_{a,n}-S)|=\operatorname{ed}_k(H_{a,n})$.
Its preimage $S'$ in $G$ satisfies
\[
\operatorname{ed}_k(G)\le |E(G-S')|\le |E(H_{a,n}-S)|
=\operatorname{ed}_k(H_{a,n}).
\]
Minimize over the complete period $1\le a\le \Pi_{<n}$.
\end{proof}
\begin{proposition}[A structural certificate for the six-vertex example]
\label{uni:prop:structural-six-obstruction}
The graph in Proposition~\ref{uni:prop:canonical-not-sufficient}
can be ruled out at starting label $a=10$ without enumerating labelings.
Indeed, $\operatorname{ed}_2(G)=2$, whereas $\operatorname{ed}_2(H_{10,6})=1$.
\end{proposition}
\begin{proof}
In $H_{10,6}$, the labels $11$ and $13$ are adjacent to all
other five labels, while the induced graph on
$\{10,12,14,15\}$ consists of the single edge $14\,15$.
Deleting $11,13$ therefore leaves one edge. On the other hand,
no two-vertex deletion leaves zero edges, since $14\,15$ and
$10\,11$ and $12\,13$ cannot all be covered by two vertices.
Hence $\operatorname{ed}_2(H_{10,6})=1$.

For $G$, use the seven-edge list of Proposition~\ref{uni:prop:canonical-not-sufficient}. The numbers of remaining edges for the fifteen deleted pairs are
\[
\begin{array}{c|rrrrrrrr}
S&01&02&03&04&05&12&13&14\\
\hline
|E(G-S)|&2&2&3&3&5&2&3&2\\[2pt]
S&15&23&24&25&34&35&45&\\
\hline
|E(G-S)|&3&3&2&3&2&4&3&\\
\end{array}
\]
The entries count the edges disjoint from the deleted pair.
Deleting $\{1,2\}$ leaves precisely $04$ and $05$, so
$\operatorname{ed}_2(G)=2$. The edge-deletion profile theorem excludes
an $a=10$ prime labeling.
\end{proof}
\begin{figure}[!htbp]
\centering
\begin{tikzpicture}[x=1cm,y=1cm,font=\small,dot/.style={circle,fill=black,inner sep=2pt},core/.style={circle,fill=blue!65!black,inner sep=2.7pt},leaf/.style={circle,fill=black!65,inner sep=1.8pt},term/.style={circle,fill=teal!70!black,inner sep=2.8pt},num/.style={circle,draw,fill=white,inner sep=1.5pt,minimum size=5.5mm},numblue/.style={num,draw=blue!70!black,fill=blue!9},numred/.style={num,draw=red!65!black,fill=red!8},boxnode/.style={rectangle,rounded corners=2pt,draw,fill=white,inner sep=3pt},blue/.style={blue!65!black,semithick},light/.style={black!60},red/.style={red!65!black,semithick}]
\coordinate (v0) at (0.000,1.400);
\coordinate (v1) at (-1.212,0.700);
\coordinate (v2) at (-1.212,-0.700);
\coordinate (v3) at (-0.000,-1.400);
\coordinate (v4) at (1.212,-0.700);
\coordinate (v5) at (1.212,0.700);
\draw[red] (v0)--(v1);
\draw[red] (v0)--(v3);
\draw[red] (v1)--(v2);
\draw[red] (v1)--(v3);
\draw[red] (v1)--(v4);
\draw[red] (v1)--(v5);
\draw[red] (v2)--(v3);
\draw[red] (v3)--(v4);
\draw[red] (v3)--(v5);
\draw[blue] (v4)--(v5);
\node[num] at (v0) {10};
\node[numred] at (v1) {11};
\node[num] at (v2) {12};
\node[numred] at (v3) {13};
\node[num] at (v4) {14};
\node[num] at (v5) {15};
\end{tikzpicture}
\caption[Two-vertex deletion in $H_{10,6}$]{Deleting the universal vertices $11,13$ (red) of $H_{10,6}$ leaves precisely the blue edge $14\,15$. In contrast the graph in Figure~\ref{fig:six-vertex-obstruction} has at least two edges after any two vertices are deleted.}
\label{fig:edge-deletion-example}
\end{figure}
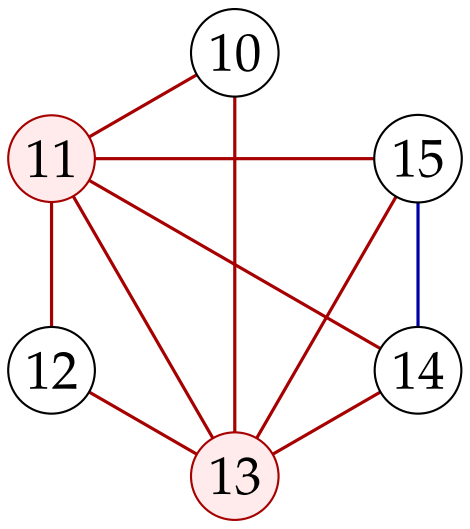

\begin{remark}
The profile obstruction is strictly stronger than the degree-sequence
and total-edge bounds for the six-vertex example: it detects a failure
of the arrangement of edges, not merely their number or individual
vertex degrees. The definition is finite and exact.
\end{remark}

\subsection{Uniform edge counts and degree-profile bounds}
\begin{proposition}[Degree profiles over all translated intervals]\label{prop:uniform-degree-profile}
For every starting integer $a\ge1$,
\[
       |E(H_{a,n})|=\frac{3n^2}{\pi^2}+O(n\log(2n)),
\]
with an absolute implied constant. If $G$ is uniformly prime, and $d_t$ and $D_t(a)$ are the respective degree sequences of $G$ and $H_{a,n}$ in nonincreasing order, then
\[
       d_t\le\min_{1\le a\le \Pi_{<n}}D_t(a),\qquad
       |E(G)|\le
       \left\lfloor\frac12\sum_{t=1}^n\min_{1\le a\le \Pi_{<n}}D_t(a)\right\rfloor.
\]
In particular the uniform-interval edge count and the canonical totient bound have the same quadratic leading coefficient.
\end{proposition}
\begin{proof}
For $1\le d<n$ let $N_d$ count the multiples of $d$ among the $n$ labels. Then $N_d=n/d+O(1)$, uniformly in $a$ and $d$. Distinct labels have gcd at most their positive difference, which is less than $n$. M\"obius inversion for the indicator of coprimality gives
\[
 |E(H_{a,n})|=\sum_{d<n}\mu_{\rm Mob}(d)\binom{N_d}{2}
 =\frac{n^2}{2}\sum_{d<n}\frac{\mu_{\rm Mob}(d)}{d^2}+O(n\log(2n)).
\]
The sum can be extended to infinity at cost $O(n)$ and equals $1/\zeta(2)=6/\pi^2$ thereafter. For the degree assertion, each labeling of $G$ into $H_{a,n}$ matches degrees of $G$ to upper bounds given by its corresponding host degrees. The ordered degree sequences therefore satisfy the coordinatewise inequalities. Minimize each coordinate over the full period and sum, using the handshake lemma.
\end{proof}

\renewcommand{\partroadmap}{%
\label{nav:part:arithmetic}
  \begin{minipage}{0.83\textwidth}
  \centering
  {\small\sffamily\bfseries\color{CoverTeal} Chapters in this part\par}
  \vspace{8pt}
  \renewcommand{\arraystretch}{1.02}
  \begin{tabular}{@{}>{\color{CoverTeal}\bfseries}r p{0.70\textwidth}@{}}
\ref{nav:chap:sieve-selection} & \hyperref[nav:chap:sieve-selection]{Sieve methods and coprime selection} \\[3pt]
\ref{nav:chap:prime-separation} & \hyperref[nav:chap:prime-separation]{Prime separation and multipartite intervals} \\[3pt]
\ref{nav:chap:prime-cover-typical} & \hyperref[nav:chap:prime-cover-typical]{Prime covering and typical intervals} \\[3pt]
\ref{nav:chap:backbones} & \hyperref[nav:chap:backbones]{Arithmetic backbone constructions} \\[3pt]
  \end{tabular}
  \end{minipage}}
\part{Arithmetic foundations}

\chapter{Sieve methods and coprime selection}\label{nav:chap:sieve-selection}

\section{Pairwise coprime representatives in consecutive blocks}\label{nav:sec:block-roots}
\begin{definition}[Coprime representatives and graph-constrained selection]\label{def:block-selection}
For prescribed subsets $I_1,\ldots,I_n$ of an integer interval, a system of representatives is a choice $x_i\in I_i$ with the $x_i$ distinct. It is pairwise coprime when $\gcd(x_i,x_j)=1$ for every $i\ne j$. More generally, for a graph on vertices $v_1,\ldots,v_n$, a graph-constrained system requires coprimality only for those pairs $i,j$ for which $v_iv_j\in E(G)$. The sets of eligible representatives may also be restricted by residue classes or endpoint exclusions.
\end{definition}

\begin{lemma}\label{lem:coprime-block-roots}
Let $n\ge2$, put $y=32n^2$ and $P=\prod_{p\le y}p$, where the product is over primes. If $L\ge32n^3P^2$, then any $n$ consecutive disjoint blocks $I_i$ of $L$ consecutive positive integers admit pairwise coprime odd representatives $x_i\in I_i$, each outside the first two positions of its block.
\end{lemma}
\begin{proof}
Let $A_i$ consist of the integers congruent to $1$ modulo $P$ in $I_i$ after deleting its first two positions. Since $L\ge4P$, we have $|A_i|\ge (L-2)/P-1\ge L/(2P)$. Choose $x_i$ independently and uniformly from $A_i$. These representatives are odd and avoid every prime at most $y$. For a prime $p>y$, the Chinese remainder theorem gives at most $L/(Pp)+1$ candidates divisible by $p$. Thus
\[
\Pr(p\mid x_i)\le 2/p+2P/L.
\]
For $i\ne j$, independence and the inequality $(u+v)^2\le2u^2+2v^2$ give
\[
\Pr(p\mid x_i,\ p\mid x_j)\le 8/p^2+8P^2/L^2.
\]
A common prime divisor must divide the nonzero difference $x_i-x_j$, so it is less than $nL$. Using $\sum_{k>y}k^{-2}\le1/y$ and at most $nL$ relevant primes, the union bound gives
\[
\Pr(\exists i<j:\gcd(x_i,x_j)>1)
\le\binom n2\left(\frac8y+\frac{8nP^2}{L}\right)
\le\binom n2\left(\frac1{4n^2}+\frac1{4n^2}\right)=\frac{n-1}{4n}<1.
\]
Hence a suitable choice exists, uniformly in the starting integer.
\end{proof}

\begin{lemma}\label{lem:restricted-roots}
Fix $n\ge2$, a nonnegative integer $h$, and a reduced residue $r$ modulo $P=\prod_{p\le32n^2}p$. For every sufficiently large integer $L$, any $n$ consecutive blocks of length $L$ admit pairwise coprime representatives congruent to $r$ modulo $P$, avoiding the first and last $h$ positions of their respective blocks.
\end{lemma}
\begin{proof}
In the proof of Lemma~\ref{lem:coprime-block-roots}, replace the candidate sets by the indicated reduced residue class after the deletions. Each has at least $(L-2h)/P-1\ge L/(2P)$ members for sufficiently large $L$. The Chinese remainder theorem gives the same upper bound $L/(Pp)+1$ for the number divisible by a prime $p>32n^2$. The identical union bound is at most $(n-1)/(4n)$ once $L\ge32n^3P^2$. No power-of-two restriction on $L$ is needed.
\end{proof}

\section{Uniform interval sieve}\label{nav:sec:sieve}
The following quantitative sieve input also applies when the sifting parameter grows.

\begin{definition}[Sifted integer sets and sieve product]\label{def:sifted-set}
For a finite set of integers $J$ and a finite set of primes $\mathcal P$, the sifted set consists of the $x\in J$ for which $p\nmid x$ for every $p\in\mathcal P$. Its cardinality is written
\[
 S(J,\mathcal P)=\#\{x\in J:\gcd(x,\prod_{p\in\mathcal P}p)=1\}.
\]
The corresponding dimension-one sieve product is $V(\mathcal P)=\prod_{p\in\mathcal P}(1-1/p)$. A reduced residue class $r\bmod d$ has $\gcd(r,d)=1$. In a translated-interval estimate, uniformity in the start means that the bounds and their constants are independent of the first integer of the interval.
\end{definition}

\begin{lemma}[Quantitative Mertens ratios]\label{lem:mertens-ratio}
For $x\ge2$,
\[
 \prod_{p\le x}(1-1/p)=\frac{e^{-\gamma}}{\log x}(1+O(1/\log x)).
\]
Consequently, for any multiplicative density $0\le g(p)\le1/p$, an absolute $B$ satisfies
\[
 \prod_{y<p\le w}(1-g(p))^{-1}
 \le \frac{\log w}{\log y}\exp(B/\log y)\quad(2\le y\le w).
\]
\end{lemma}
\begin{proof}
For the error term, the identity
$\sum_{n\le x}\Lambda(n)\lfloor x/n\rfloor=\log(\lfloor x\rfloor!)$,
Stirling's formula and Chebyshev's estimate $\sum_{n\le x}\Lambda(n)\ll x$ give
$\sum_{n\le x}\Lambda(n)/n=\log x+O(1)$, where $\Lambda(n)$ is the von Mangoldt function. Removing higher prime powers costs $O(1)$ since $\sum_p\sum_{j\ge2}(\log p)/p^j<\infty$. Partial summation gives
$\sum_{p\le x}1/p=\log\log x+C_1+O(1/\log x)$:
the integral of the bounded error against $dt/(t\log^2t)$ has convergent tail $O(1/\log x)$. In the logarithm of the prime product the terms of order $p^{-2}$ and higher have convergent sum with tail $O(1/x)$. Mertens' theorem identifies the constant as $e^{-\gamma}$. The ratio of two full products has the stated bound, increasing $B$ for bounded $y$. Reducing local densities or omitting primes only decreases the inverse product.
\end{proof}

\begin{lemma}[Uniform level-dependent sieve]\label{lem:level-dependent-sieve}
Let $J$ consist of $M$ consecutive terms of an arithmetic progression of positive integer difference $d$. Let $\mathcal P$ be any subset of primes at most $z$, none dividing $d$. Put $D=\lfloor M^{3/4}\rfloor$, $s=\log D/\log z$, and $V=\prod_{p\in\mathcal P}(1-1/p)$. For an absolute sufficiently large $s_0$ and $2\le z\le D^{1/s_0}$,
\[
 \#\{x\in J:p\nmid x\ (p\in\mathcal P)\}
 =MV(1+O(e^{-s}))+O(M^{3/4}),
\]
with absolute implied constants, even when $s=s(M)$ grows.
\end{lemma}
\begin{proof}
For every squarefree $m$ supported on $\mathcal P$, the progression indices of the multiples of $m$ form a single residue class modulo $m$. Their count is $M/m+r_m$, $|r_m|\le1$. Regard the sieving event for every prime outside $\mathcal P$ as empty. Set $g(p)=1/p$ for $p\in\mathcal P$ and $g(p)=0$ otherwise, extending multiplicatively to squarefree integers; set $r_m=0$ if $m$ contains an excluded prime. The dimension-one product condition of Ford holds with an absolute constant: Lemma~\ref{lem:mertens-ratio} bounds the inverse product over $y<p\le w$ by $(\log w/\log y)\exp(B/\log y)$ for all prime subsets. If the lower endpoint is included, at most one additional factor is introduced; its logarithm is at most $1/(y-1)\le1/\log y$ when $y$ is prime. Thus $B+1$ suffices for the inclusive condition. The constants are independent of the progression and the prime subset.

Replace a nonintegral $z\ge2$ by $z_0=\lfloor z\rfloor$ without changing the primes being sifted. Ford's fundamental lemma~\cite[Theorem~3.6(a),(b)]{FordSieve2023} gives upper and lower weights of absolute value at most one, supported on squarefree $m\le D$ whose primes are at most $z_0$. In its notation the parameter is $s'=\max(100,\log D/\log z_0)$. Taking the absolute $s_0$ in our statement at least $100$ gives $s'\ge s\ge s_0$. With the dimension and product constant fixed, the relative error in that theorem is bounded by
\[
 C\exp(-s'\log s'+s'\log\log\log s'+C's')=O(e^{-s'}),
\]
for all sufficiently large $s'$ because $\log s'-\log\log\log s'-C'\to\infty$. Enlarge $s_0$ accordingly. The absolute remainder sum is at most $D$, since there are at most $D$ squarefree integers in the support and each remainder has modulus at most one. This gives $MV(1+O(e^{-s}))+O(M^{3/4})$ with absolute constants even for growing $s$. If an application uses a cutoff below two, it sifts no primes and the count is exactly $M$.
\end{proof}

\begin{lemma}[Uniform interval sieve]\label{lem:uniform-interval-sieve}
There exists an absolute $\delta\in(0,1/2)$ with the following property. Let $J$ consist of $M$ consecutive terms of an arithmetic progression with arbitrary positive integer common difference $d$. If $\mathcal P$ is any set of primes not dividing $d$, all at most $M^\delta$, then, uniformly in $J$, $d$ and $\mathcal P$ as $M\to\infty$,
\[
 \#\{x\in J:p\nmid x\text{ for every }p\in\mathcal P\}
 \asymp M\prod_{p\in\mathcal P}(1-1/p).
\]
The upper bound holds for all $M\ge1$ by enlarging its constant.
\end{lemma}
\begin{proof}
Apply Lemma~\ref{lem:level-dependent-sieve} with $z=M^{1/u}$ for a sufficiently large fixed $u$. Since $D=\lfloor M^{3/4}\rfloor$, its parameter $s$ is at least $u/2$ for large $M$. Choose $u$ so that the relative error is at most $1/2$, and put $\delta=1/u$. The sieve product is $\gg1/\log(2M)$, so $O(M^{3/4})$ is smaller than the main term. For bounded $M$, the count is at most $M$ and the product is bounded away from zero, giving the upper bound on enlarging the constant.
\end{proof}

\begin{corollary}[Arbitrarily accurate sieve at a small power cutoff]\label{cor:accurate-interval-sieve}
For each $0<\rho<1$ there exists $\delta_\rho>0$ such that, under the assumptions of Lemma~\ref{lem:uniform-interval-sieve} with sieving primes at most $M^{\delta_\rho}$, the number of surviving elements is between
\[
 (1-\rho)M\prod_{p\in\mathcal P}(1-1/p)
 \quad\text{and}\quad
 (1+\rho)M\prod_{p\in\mathcal P}(1-1/p)
\]
for all sufficiently large $M$, uniformly in the progression and the sieving prime set.
\end{corollary}
\begin{proof}
In Lemma~\ref{lem:level-dependent-sieve} choose the fixed $u$ sufficiently large that the relative error $O(e^{-u/2})$ is at most $\rho/2$ and take $\delta_\rho=1/u$. The additive remainder is at most $\rho MV/2$ for all sufficiently large $M$, since $V\gg1/\log(2M)$. All constants are independent of the progression and prime subset.
\end{proof}

\section{Uniform coprime sets and graph-constrained block selection}\label{nav:sec:coprime-sets}
\label{sec:uniform-coprime-sets}
\begin{definition}[Rough integers]\label{def:rough}
A positive integer is called $y$-rough if it has no prime divisor at most $y$ (the integer $1$ is included).
\end{definition}

The starting integer of an interval in this section is unrestricted.

\begin{definition}[Noncoprimality conflict graph]\label{def:conflict}
Given a set of distinct positive integers, its noncoprimality conflict graph has these integers as vertices, with an edge between two distinct integers precisely when their greatest common divisor exceeds one. Its independent sets are exactly the pairwise coprime subsets.
\end{definition}

\begin{lemma}[Linear sieve in arbitrary intervals]\label{lem:interval-linear-sieve}
Fix $0<\varepsilon<1/2$, a positive integer $d$ and a residue $r$ coprime to $d$. For any interval $J$ of $M$ consecutive positive integers and any $2\le y\le M^{1/2-\varepsilon}$, the number of $y$-rough elements of $J$ congruent to $r$ modulo $d$ is
\[
 \gg_{d,\varepsilon} \frac{M}{\log(2y)},
\]
uniformly in $y$ and the starting integer, for sufficiently large $M$. In particular the weaker estimate $\gg_{d,\varepsilon}M/\log M$ holds throughout this range.
\end{lemma}
\begin{proof}
The terms of $J$ in the given residue class form a progression of length $X=M/d+O(1)$. For a squarefree integer $m$ coprime to $d$, the Chinese remainder theorem gives $X/m+O(1)$ terms divisible by $m$. The primes dividing $d$ already divide none of the terms. Apply the lower bound of the linear sieve with sifting limit $z=2y$ and level $D=z^s$, where $s$ is fixed with $2<s<\min\{4,1/(1/2-\varepsilon)\}$. Its dimension-one local density is $1/p$ for the primes not dividing $d$. The absolute remainder sum up to $D$ is $O(D)=O(M^{1-\eta})$ for some fixed $\eta>0$, uniformly in the permitted $y$. The local product is comparable to $1/\log(2y)$ by Mertens' theorem. The dimension-one product condition follows from Lemma~\ref{lem:mertens-ratio}, with omission of the finitely many primes dividing the fixed $d$ changing only a constant. The linear sieve lower function is positive for $s>2$; in our range it is $2e^\gamma\log(s-1)/s$ (see~\cite[Theorem~21.9, equation (21.66)]{MontgomeryVaughan2026}). Since $D=o(M/\log(2y))$ uniformly, this gives the desired lower bound for $y$ above a sufficiently large fixed constant (so that the asymptotic sieve error is smaller than this positive lower function). For the remaining bounded values of $y$, direct counting in residue classes modulo the fixed product of the relevant primes gives the same estimate on decreasing the constant. The sifted labels avoid every prime at most $y$, irrespective of the endpoint convention at $z$. All remainder bounds are independent of the starting integer.
\end{proof}

\begin{corollary}[Linear sieve with a subset of small primes]\label{cor:linear-sieve-subset}
Fix $0<\varepsilon<1/2$ and a reduced residue class $a\bmod d$. Let $J$ be an interval of $M$ consecutive positive integers, let $2\le y\le M^{1/2-\varepsilon}$, and let $\mathcal P$ be an arbitrary set of primes at most $y$ not dividing $d$. Then the number of elements in $J$ in that residue class avoiding all primes of $\mathcal P$ is
\[
 \gg_{d,\varepsilon} M\prod_{p\in\mathcal P}(1-1/p),
\]
uniformly in $\mathcal P$, $y$ and the starting integer, for sufficiently large $M$.
\end{corollary}
\begin{proof}
Use the proof of Lemma~\ref{lem:interval-linear-sieve}, now with sieve density $1/p$ for $p\in\mathcal P$ and zero for other primes. The dimension-one product upper condition holds uniformly because every ratio of sieve products is bounded by the corresponding ratio for the full set of primes, to which Mertens' estimate applies. The absolute remainder sum is still $O((2y)^s)$ for the fixed $s>2$ chosen there. The new main-term product is at least the full prime product, hence $\gg1/\log(2y)$, so the same relative error and positivity argument applies. For bounded $y$ there are only finitely many sieving prime sets, covered uniformly by direct residue counting.
\end{proof}

\Needspace{5\baselineskip}
\begin{lemma}[Few conflicts among rough labels]\label{lem:rough-label-conflicts}
For $2\le y\le N^{1/2}$, in any interval $I$ of $N$ consecutive positive integers the number of unordered pairs of distinct $y$-rough labels that are not coprime is
\[
 O\left(\frac{N^2}{y(\log(2y))^3}\right).
\]
In particular, for $N^{1/4}\le y\le N^{1/2}$ this is $O(N^2/(y(\log N)^3))$.
\end{lemma}
\begin{proof}
For each prime $p>y$, let $m_p$ count the $y$-rough labels in $I$ divisible by $p$. Any noncoprime pair of distinct rough labels has a common prime divisor $y<p<N$, since it divides the difference. The conflict count is at most $\sum_{y<p<N}\binom{m_p}{2}$.

For $y<p\le N^{3/4}$, the quotients of all multiples of $p$ in $I$ form an interval of $M_p=N/p+O(1)$ consecutive integers. Put $z=\min\{y,M_p^\delta\}$ for the absolute $\delta<1/4$ in Lemma~\ref{lem:uniform-interval-sieve}. Every rough multiple of $p$ has a quotient avoiding primes at most $z$. Since $M_p\gg N^{1/4}$ and $y\le\sqrt N$, we have $\log(2z)\gg_\delta\log(2y)$, uniformly. The upper bound of that lemma and Mertens' estimate give
\[
 m_p\ll \frac{N}{p\log(2y)}.
\]
For $p>N^{3/4}$ use $m_p\le N/p+1\le2N/p$ when $p<N$. The Chebyshev upper bound for the number of primes gives $\sum_{p>u}p^{-2}\ll 1/(u\log(2u))$ for $u\ge2$, by dyadic summation. Thus
\[
 \sum_{y<p<N}\binom{m_p}{2}
 \ll \frac{N^2}{y(\log(2y))^3}
      +\frac{N^{5/4}}{\log N}
 \ll \frac{N^2}{y(\log(2y))^3},
\]
because $y\le\sqrt N$. All estimates are uniform in the starting integer; finitely many small $N$ can be absorbed into the implied constant.
\end{proof}

The following strengthening of the interval coprime-subset argument uses the near-square-root rough-number estimate of McNew~\cite[Lemma~2.1]{McNew2020}. The additional requirements are the two prescribed reduced classes and the distinguished first block.

\begin{theorem}[Coprime representatives with one distinguished block]\label{thm:concentrated-coprime-roots}
Fix $\kappa>0$, a nonnegative integer $h$, and coprime pairs of integers $(r_j,d_j)$ with $d_j\ge1$ for $j=1,2$. There is a constant $c>0$, depending only on these parameters, with the following property for every sufficiently large $N$. Suppose an interval $I$ of $N$ consecutive positive integers contains disjoint subintervals $I_1,I_2$ of lengths at least $\kappa N$. After removing their first and last $h$ positions, one can choose pairwise coprime labels comprising one element of $I_1$ congruent to $r_1$ modulo $d_1$ and at least $\lfloor c\sqrt N/\log N\rfloor$ elements of $I_2$ congruent to $r_2$ modulo $d_2$.
\end{theorem}
\begin{proof}
McNew~\cite[Lemma~2.1]{McNew2020}, using the linear sieve, shows that for an absolute constant $C_0>0$ every interval of length $C_0t$ contains $\gg t/(\log t)^2$ positive integers with no prime factor smaller than $\sqrt t$ (rounding the interval length up if necessary).

In the $j$th trimmed interval the labels of the prescribed residue class are $u_j+d_j i$ for $0\le i<M_j$, where $M_j\gg N$ and $\gcd(u_j,d_j)=1$. Choose $t=\lfloor\lambda N\rfloor$ with a sufficiently small fixed $\lambda>0$ so that $\lceil C_0t\rceil+1\le M_j$ for both $j$. For each prime $p<\sqrt t$ not dividing $d_j$, prescribe
\[
 B_j\equiv u_jd_j^{-1}\pmod p.
\]
By the Chinese remainder theorem these conditions have a positive integer solution $B_j$. For such primes, $p\mid B_j+i$ if and only if $p\mid u_j+d_ji$; primes dividing $d_j$ divide no term of the progression. Apply McNew's lemma to an auxiliary interval of consecutive integers starting at $B_j$, of length at least $C_0t$ and contained in $\{B_j,\ldots,B_j+M_j-1\}$. Every integer in this interval with no prime factor below $\sqrt t$ supplies a progression term with the same property. Thus for the common cutoff $y=\frac12\sqrt t$ the sets $A_j$ of $y$-rough labels in the trimmed subintervals and specified classes satisfy
\[
 |A_j|\gg \frac{N}{(\log N)^2}.
\]
Here $y\asymp\sqrt N$, and we may assume $N^{1/4}\le y\le\sqrt N$.

By Lemma~\ref{lem:rough-label-conflicts}, the number of conflicts among all $y$-rough labels of $I$ is $E\ll N^{3/2}/(\log N)^3$. Averaging over $A_1$ shows that some $x\in A_1$ has at most $O(E/|A_1|)=O(\sqrt N/\log N)$ conflicting neighbors in $A_2$. Removing those neighbors leaves a set $B\subseteq A_2$ of size $\gg N/(\log N)^2$, with every member coprime to $x$.

Form the graph on $B$ with edges joining noncoprime pairs. If its edge count is $e\le E$, its independence number is at least $|B|^2/(|B|+2e)$: averaging the vertices that precede all their neighbors in a random ordering gives $\sum_{v\in B}(1+\deg(v))^{-1}$, bounded below by this expression by Cauchy--Schwarz. Consequently,
\[
 \frac{|B|^2}{|B|+2e}
 \gg \frac{N^2/(\log N)^4}{N+N^{3/2}/(\log N)^3}
 \gg \frac{\sqrt N}{\log N}.
\]
An independent set of this size together with $x$ gives the required labels. All bounds are uniform in the original starting integer.
\end{proof}

\begin{theorem}[Graph-constrained block selection]\label{thm:graph-block-selection}
Fix $0<\varepsilon<1$, a nonnegative integer $h$, and a reduced residue $r$ modulo a fixed positive integer $d$. Let $G$ have an ordering of its $n$ vertices with every edge joining positions whose difference is at most $b$, and let $\Delta=\Delta(G)$ and $D_0=\Delta+1$. There is a constant $C$, depending only on the fixed parameters, such that if
\[
 L\ge C\left(D_0^{2+\varepsilon}
 +D_0\log(b+2)\log\bigl(2+D_0\log(b+2)\bigr)\right),
\]
then from any $n$ consecutive blocks $I_i$ of $L$ consecutive positive integers one can select representatives $x_i\in I_i$ such that each is congruent to $r$ modulo $d$, avoids the first and last $h$ positions of its block, and $\gcd(x_i,x_j)=1$ for every edge $v_iv_j$ of $G$.
\end{theorem}
\begin{proof}
Choose a fixed $\sigma>0$ small enough that $(2+\varepsilon)(1/2-\sigma)>1$. Put $y=L^{1/2-\sigma}$. Let $A_i$ be the $y$-rough elements in the required residue class of block $i$ after its two boundary exclusions. By Lemma~\ref{lem:interval-linear-sieve} (with a smaller margin if necessary) each $A_i$ has size $\gg L/\log L$, with constants depending only on the fixed parameters. Select $x_i$ independently and uniformly from these sets.

For an edge $v_iv_j$, consider the bad event $\gcd(x_i,x_j)>1$. Any common prime divisor is greater than $y$ and smaller than $(b+1)L$. For $y<p\le L$, each block contains at most $L/p+1\le2L/p$ multiples of $p$. Thus the total probability bound for primes in this range, by independence of the two representatives and $\sum_{m>y}m^{-2}\ll1/y$, is $O((\log L)^2/y)$.

For $p>L$, there is at most one multiple of $p$ in each block. Moreover, only primes dividing at least one of the $2L-1$ possible positive differences of labels in the two blocks can contribute. Each such difference is less than $(b+1)L$ and has at most $\log((b+1)L)/\log L$ distinct prime factors greater than $L$. Thus there are at most $2L\log((b+1)L)/\log L$ relevant large primes. Each contributes a probability at most $1/(|A_i||A_j|)\ll(\log L)^2/L^2$. Combining the two ranges gives the uniform bound
\[
 \Pr(\gcd(x_i,x_j)>1)
 \ll \frac{(\log L)^2}{L^{1/2-\sigma}}
     +\frac{\log L\,\log((b+1)L)}{L}.
 \tag{\ref{thm:graph-block-selection}a}\label{eq:block-conflict-prob}
\]
Each bad event depends only on the two selected labels at the endpoints of its edge and is mutually independent of all bad events on disjoint edges. Its dependency degree is at most $2\Delta-2$ when there is an edge. The symmetric Lov\'asz local lemma therefore ensures that all bad events can be avoided if their probability bound is sufficiently small compared with $1/D_0$.

We verify that the stated lower bound on $L$ suffices. Multiplication of the first term of~\eqref{eq:block-conflict-prob} by $D_0$ gives a quantity uniformly as small as desired after enlarging $C$, since $L\ge C D_0^{2+\varepsilon}$ and $(2+\varepsilon)(1/2-\sigma)>1$. This follows from the eventual decrease of $(\log L)^2/L^{1/2-\sigma}$ and the boundedness of $D_0^{1-(2+\varepsilon)(1/2-\sigma)}(1+\log D_0)^2$. The part $D_0(\log L)^2/L$ of the second term is no larger than the first multiplied term. For the other part set $R=D_0\log(b+2)$; then $L\ge CR\log(2+R)$. Since $\log L/L$ decreases for $L>e$,
\[
 \frac{D_0\log(b+1)\log L}{L}
 \le \frac{R\log(CR\log(2+R))}{CR\log(2+R)}.
\]
The last expression is $O((1+\log C)/C)$ uniformly for $R\ge\log2$. Enlarging $C$ thus makes the local lemma applicable. If there is no edge, no bad event must be excluded. The resulting representatives have the required properties.
\end{proof}

\begin{corollary}[Several distinguished blocks]\label{cor:multi-distinguished-roots}
Fix a positive integer $t$, a constant $\kappa>0$, a nonnegative integer $h$, and $t+1$ fixed reduced residue classes. Suppose an interval of $N$ consecutive positive integers contains $t+1$ disjoint subintervals of lengths at least $\kappa N$. After excluding their first and last $h$ positions, for every sufficiently large $N$ one can select one label from each of the first $t$ subintervals and at least $c\sqrt N/\log N$ labels from the last subinterval, all pairwise coprime and in their prescribed classes. The constant $c>0$ depends only on the fixed parameters.
\end{corollary}
\begin{proof}
Use the near-square-root rough-number estimate in the proof of Theorem~\ref{thm:concentrated-coprime-roots}; the common cutoff $y\asymp\sqrt N$ can be chosen for all the finitely many intervals and moduli. This gives candidate sets of size $\gg N/(\log N)^2$. The entire conflict graph on rough labels in the original interval has $E\ll N^{3/2}/(\log N)^3$ edges by Lemma~\ref{lem:rough-label-conflicts}.

Choose one representative from the first candidate set having at most $O(E/(N/(\log N)^2))=O(\sqrt N/\log N)$ neighbors in the union of the remaining sets, using averaging. Delete its conflicting neighbors from those sets. Repeat with the second set and so forth. Since $t$ is fixed, all remaining sets retain size $\gg N/(\log N)^2$ at each step, and previous selections are coprime to every surviving label. After $t$ such selections, apply the independent-set bound used in Theorem~\ref{thm:concentrated-coprime-roots} to the final set. It gives an independent set of size $\gg\sqrt N/\log N$, all of whose members are coprime to the selected representatives.
\end{proof}

\begin{lemma}[Rough roots with a large compatible remainder]\label{lem:cover-roots}
Fix a positive integer $t$, $\kappa>0$, a nonnegative integer $h$, and $t+1$ fixed reduced residue classes. Let an interval of $N$ consecutive positive integers contain $t+1$ disjoint subintervals of lengths at least $\kappa N$. Exclude the first and last $h$ positions of each subinterval. There are constants $c_1,c_2>0$ such that for all sufficiently large $N$, whenever
\[
 t\le m\le c_1\sqrt N/\log N,\qquad 0\le w\le c_2N,
\]
we may select $m$ pairwise coprime \emph{root labels}, one in each of the first $t$ subintervals and $m-t$ in the last, together with $w$ further distinct labels in the last subinterval. Every further label is coprime to every root label, but the further labels need not be pairwise coprime. All labels are in the prescribed classes of their respective subintervals.
\end{lemma}
\begin{proof}
Use the rough candidate sets in the proof of Corollary~\ref{cor:multi-distinguished-roots}, with common cutoff $y\asymp\sqrt N$. Each has size $\gg N/(\log N)^2$. We first bound the number of pairs of distinct labels of the original interval in which the first label is $y$-rough and the pair is noncoprime. For $y<p\le N^{3/4}$, the number of rough multiples of $p$ is $O(N/(p\log N))$ by the quotient-sieve estimate in Lemma~\ref{lem:rough-label-conflicts}; the number of arbitrary multiples is at most $2N/p$. For $N^{3/4}<p<N$ use $2N/p$ for both. Every common prime of distinct labels is below $N$. Summing over primes, using the same prime reciprocal-square bound as in that lemma, gives at most
\[
 O\left(\frac{N^2}{y\log y\log N}
              +\frac{N^2}{N^{3/4}\log N}\right)
 =O\left(\frac{N^{3/2}}{(\log N)^2}\right)
\]
such ordered pairs.

Consequently, for any fixed sufficiently large $K$, at most $O(N/(K(\log N)^2))$ rough labels have more than $K\sqrt N$ noncoprime neighbors among all labels of the interval. Choose $K$ large enough that excluding these labels leaves $\gg N/(\log N)^2$ candidates in every set. The conflict graph among these candidates still has the bound in Lemma~\ref{lem:rough-label-conflicts}. The averaging and independent-set argument of Corollary~\ref{cor:multi-distinguished-roots} therefore supplies $m$ roots as required for sufficiently small $c_1$.

The entire last trimmed subinterval in its prescribed class has $\gg N$ labels (without any roughness requirement). Exclude the chosen roots and all labels noncoprime to at least one root. Since every root is among the retained rough candidates, at most $m(1+K\sqrt N)=O(N/\log N)$ labels are lost. For sufficiently large $N$ at least $c_2N$ labels remain for a fixed $c_2>0$. Any $w$ of them give the further labels.
\end{proof}

\begin{lemma}[Prescribed rough roots with uniformly few conflicts]\label{lem:good-exceptional-roots}
Fix a finite collection of reduced residue classes and disjoint subintervals of an interval $I$ of $N$ consecutive positive integers, each of length at least $\kappa N$ for fixed $\kappa>0$. Exclude a fixed number of positions at both ends of each subinterval. Designate one subinterval as the bulk block and prescribe zero or one representatives in each other subinterval. For a constant $K$ depending only on these fixed parameters, and for $m\le c\sqrt N/\log N$ with a sufficiently small positive $c$, one can choose $m$ distinct mutually coprime representatives in the prescribed classes and blocks, with all nondistinguished representatives in the bulk block, provided $m$ is at least the prescribed number outside the bulk. Each chosen label has at most $K\sqrt N$ noncoprime neighbors among all the other labels of $I$.
\end{lemma}
\begin{proof}
Use the candidate sets with common roughness cutoff $y\asymp\sqrt N$ in the proof of Corollary~\ref{cor:multi-distinguished-roots}. In every block they have size $\gg N/(\log N)^2$. The mixed rough--arbitrary conflict estimate in the proof of Lemma~\ref{lem:cover-roots} shows that at most $O(N/(K(\log N)^2))$ rough labels have more than $K\sqrt N$ conflicts among the labels of $I$. Choose $K$ sufficiently large that after discarding all these labels each candidate set still has size $\gg N/(\log N)^2$.

Choose each prescribed outer representative in turn, deleting from the other sets its at most $K\sqrt N$ conflicts. There are only a fixed number of such representatives, so all remaining candidate sets retain their lower-bound order. The pool left in the bulk block has size $\gg N/(\log N)^2$ and at most $O(N^{3/2}/(\log N)^3)$ conflict edges by Lemma~\ref{lem:rough-label-conflicts}. The independent-set bound in the proof of Theorem~\ref{thm:concentrated-coprime-roots} supplies $\gg\sqrt N/\log N$ mutually coprime labels in this pool. Choose the required number from them. This argument includes zero prescribed outer representatives and zero bulk demand; if no representatives are required there is nothing to choose.
\end{proof}

\begin{theorem}[Square-root sieve refinement of block selection]\label{thm:graph-block-square-root}
Under the hypotheses of Theorem~\ref{thm:graph-block-selection}, with $h$ and the reduced residue class fixed, a sufficient block length is also
\[
 L\ge C\left(D_0^2(\log(2D_0))^2+
        D_0\log(b+2)\bigl(\log(2+D_0\log(b+2))\bigr)^3\right),
\]
where $C$ depends only on these fixed parameters.
\end{theorem}
\begin{proof}
For sufficiently large $L$, use the near-square-root rough-number estimate as in Theorem~\ref{thm:concentrated-coprime-roots}, now in each block of length $L$ with the prescribed fixed boundary exclusions and residue class. For a common cutoff $y\asymp\sqrt L$ this gives sets $A_i$ of size $\gg L/(\log L)^2$. Choose a representative independently and uniformly from each $A_i$.

For any prime $y<p\le L^{3/4}$, the quotients of the multiples of $p$ in a block lie in a consecutive interval of length $M_p=L/p+O(1)$. Sieve them by the primes up to $M_p^\delta$ with the fixed $\delta<1/4$ from Lemma~\ref{lem:uniform-interval-sieve}; these are smaller than $y$. By that lemma and Mertens' estimate, the number of rough multiples is $O(L/(p\log L))$. Thus the probability that both representatives on an edge are divisible by such a $p$ is $O((\log L)^2/p^2)$. Summing over $p>y$ using $\sum_{p>y}p^{-2}\ll1/(y\log y)$ gives $O(\log L/\sqrt L)$. For $L^{3/4}<p\le L$, the trivial bound $L/p+1$ on multiples gives total probability
\[
 O\left((\log L)^4\sum_{p>L^{3/4}}p^{-2}\right)
 =O((\log L)^3/L^{3/4})
 =o(\log L/\sqrt L).
\]
For $p>L$, the count of relevant primes dividing possible differences on an edge is at most $2L\log((b+1)L)/\log L$, as in Theorem~\ref{thm:graph-block-selection}, and each prime corresponds to at most one candidate in each block. Its conflict probability is $O((\log L)^4/L^2)$. Consequently the bad-event probability for any edge is at most a constant times
\[
 \frac{\log L}{\sqrt L}+
 \frac{(\log L)^3\log((b+1)L)}{L}.
\]
The dependency degree remains at most $2\Delta-2$ when edges exist.

To apply the symmetric local lemma, multiply this estimate by $D_0$. The function $\log L/\sqrt L$ is eventually decreasing, and at $L=CD_0^2(\log(2D_0))^2$ the first multiplied term is $O((1+\log C)/\sqrt C)$ uniformly in $D_0$. The part $D_0(\log L)^4/L$ of the second is no larger than the first for sufficiently large $L$. For the remaining part put $R=D_0\log(b+2)$ and use the eventual decrease of $(\log L)^3/L$ at $L\ge CR(\log(2+R))^3$; its bound is $O((1+\log C)^3/C)$ uniformly in $R\ge\log2$. Increasing $C$ makes these as small as required by the local lemma. When there are no edges the selection needs no local lemma, since the candidate sets are nonempty. This proves the result.
\end{proof}

\section{Degeneracy-sensitive selection in prescribed subintervals}\label{nav:sec:degenerate-selection}
\begin{definition}[Degeneracy ordering]\label{def:degeneracy}
An ordering of the vertices of a graph is a $D$-degeneracy ordering if each vertex has at most $D$ neighbors preceding it. A graph is $D$-degenerate if it admits such an ordering.
\end{definition}

In particular, forests are $1$-degenerate, and simple planar graphs are $5$-degenerate. The ordinary prime-labeling results of Haxell, Pikhurko and Taraz~\cite{uni:Haxell} use degeneracy together with separator hypotheses to embed graphs into the coprimality graph on $1,\ldots,n$. Here we allow extra labels, require uniformity over arbitrary translated intervals, and permit prescribed residue classes in several blocks; no separator or maximum-degree hypothesis is imposed.

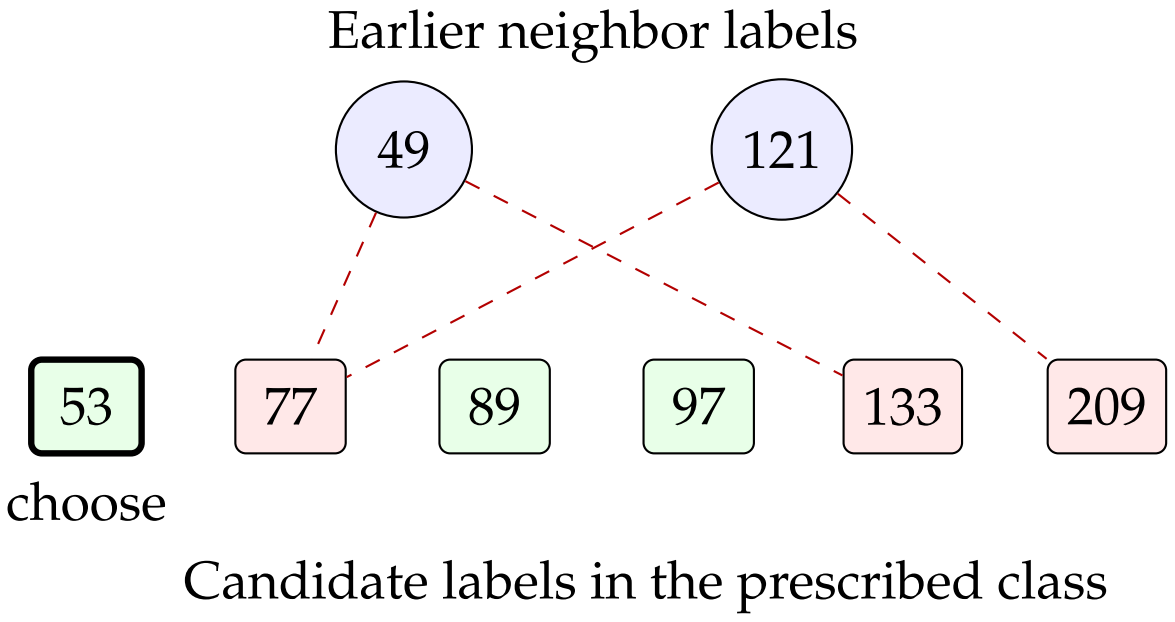
\begin{figure}[htbp]
\centering
\begin{tikzpicture}[font=\small,lab/.style={draw,rounded corners=2pt,minimum width=0.73cm,minimum height=0.62cm},older/.style={circle,draw,fill=blue!8,minimum size=0.9cm},blocked/.style={lab,fill=red!9},available/.style={lab,fill=green!9}]
\node[older] (a) at (2.1,1.7) {$49$};
\node[older] (b) at (4.6,1.7) {$121$};
\node at (3.35,2.45) {Earlier neighbor labels};
\node[available,very thick] (c1) at (0,0) {$53$};
\node[blocked] (c2) at (1.35,0) {$77$};
\node[available] (c3) at (2.7,0) {$89$};
\node[available] (c4) at (4.05,0) {$97$};
\node[blocked] (c5) at (5.4,0) {$133$};
\node[blocked] (c6) at (6.75,0) {$209$};
\draw[red!70!black,dashed] (a)--(c2);
\draw[red!70!black,dashed] (a)--(c5);
\draw[red!70!black,dashed] (b)--(c2);
\draw[red!70!black,dashed] (b)--(c6);
\node[anchor=north] at (0,-.36) {choose};
\node[anchor=north] at (3.7,-.88) {Candidate labels in the prescribed class};
\end{tikzpicture}
\caption[Greedy coprime-representative selection]{A greedy selection step illustrated by $5$-rough candidates congruent to $1$ modulo $4$. The earlier neighbors have labels $49$ and $121$; dashed edges mark noncoprime pairs. The chosen label $53$ is coprime to both, as are the other available choices $89$ and $97$. Previously used labels are also excluded in the selection theorem.}
\label{fig:degenerate-selection}
\end{figure}

\begin{theorem}[Degeneracy-sensitive coprime selection]\label{thm:degenerate-selection}
Fix an integer $h\ge1$, a real $\kappa>0$, a nonnegative integer $b$, and reduced residue classes $a_j\bmod m_j$ for $1\le j\le h$. For each $\varepsilon>0$ there exists $C_\varepsilon$, depending also on these fixed parameters, with the following property. Let $G$ be a $D$-degenerate graph of order $n\ge1$, and prescribe a block index $j(v)\in\{1,\ldots,h\}$ for each vertex $v$. Suppose $I$ is any interval of $N$ consecutive positive integers containing disjoint subintervals $I_1,\ldots,I_h$ of lengths at least $\kappa N$. If
\[
 N\ge C_\varepsilon\left(n\log(D+2)+(D+1)^{2+\varepsilon}\right),
\]
there is an injection $f:V(G)\to I$ such that $f(v)$ belongs to $I_{j(v)}$, avoids its first and last $b$ positions, and satisfies $f(v)\equiv a_{j(v)}\pmod{m_{j(v)}}$. Moreover, $\gcd(f(u),f(v))=1$ on every edge $uv$ of $G$.
\end{theorem}
\begin{proof}
Choose a fixed $\lambda\in(0,1/2)$ with $(2+\varepsilon)(1/2-\lambda)>1$, and set $y=A(D+1)$, where $A\ge2$ is a sufficiently large constant to be specified. By increasing $C_\varepsilon$ as a function of $A$, we have $y\le (\kappa N/2)^{1/2-\lambda}$ and each trimmed block has length at least $\kappa N/2$. Put $R=\log(2y)$ and let $A_j$ be the $y$-rough labels in the trimmed block $I_j$ in its prescribed class. Lemma~\ref{lem:interval-linear-sieve} yields
\[
 |A_j|\ge c_0N/R\qquad(1\le j\le h),
\]
where $c_0>0$ depends only on the fixed parameters and $\lambda$, not on $D$, $A$ or $N$.

Form a conflict graph on $\bigcup_j A_j$ with edges joining distinct noncoprime labels. Its edge count $E$ is at most $C_0N^2/(yR^3)$ by Lemma~\ref{lem:rough-label-conflicts}, with an absolute $C_0$. Set
\[
 T=\frac{c_0 N}{4(D+1)R}.
\]
The number of labels in the union having conflict degree greater than $T$ is at most $2E/T$, and hence at most
\[
 \frac{8C_0(D+1)N}{c_0 yR^2}
 =\frac{8C_0N}{c_0 A R^2}.
\]
Choose $A$ so large that $8C_0/(c_0 A\log(2A))\le c_0/2$. Then fewer than or equal to $c_0N/(2R)$ labels need to be deleted from the entire union. Let $B_j$ be the labels remaining in $A_j$; each satisfies $|B_j|\ge c_0N/(2R)$, and every remaining label has at most $T$ conflicting labels in the original union.

Now take a $D$-degeneracy ordering of $G$ and choose a label for each vertex in that order, from the appropriate set $B_j$. At the step for a vertex $v$, exclude the at most $n-1$ previously chosen labels and all labels conflicting with one of the at most $D$ previously labeled neighbors. At most $n-1+DT$ candidates are excluded. Since $R=\log(2A(D+1))\ll_A\log(D+2)$, increasing $C_\varepsilon$ ensures $n\le c_0N/(8R)$. Consequently
\[
 n-1+DT<\frac{3c_0N}{8R}<|B_{j(v)}|.
\]
Thus each step is possible (Figure~\ref{fig:degenerate-selection}). Every edge joins two vertices one of which is processed later; its choice avoids the conflict with the earlier endpoint. This proves the injective coprime selection uniformly in the translated interval.
\end{proof}

The essential difference from the one-block-per-vertex selection problem is that the large subintervals may be shared by many vertices. Pruning the rough-number conflict graph gives a uniform supply of usable labels in each prescribed block; degeneracy, rather than maximum degree, controls the number of conflicts to avoid at a greedy step.

\begin{lemma}[Mixed roughness conflicts]\label{lem:mixed-roughness-conflicts}
Let $2\le y\le z\le\sqrt N$. In any interval of $N$ consecutive positive integers, the number of ordered pairs of distinct labels $(x,x')$ with $x$ $z$-rough, $x'$ $y$-rough, and $\gcd(x,x')>1$ is
\[
 O\left(\frac{N^2}{z(\log(2z))^2\log(2y)}\right).
\]
The implied constant is absolute.
\end{lemma}
\begin{proof}
Any common prime of distinct labels satisfies $z<p<N$. For $z<p\le N^{3/4}$ the quotient-sieve argument of Lemma~\ref{lem:rough-label-conflicts}, applied separately to the two cutoffs, bounds the numbers of multiples of $p$ of the two sorts by $O(N/(p\log(2z)))$ and $O(N/(p\log(2y)))$. Their product bounds the number of ordered pairs contributed by $p$. Summing with $\sum_{p>z}p^{-2}\ll1/(z\log(2z))$ proves the desired estimate in this range. For $p>N^{3/4}$ use $2N/p$ for both counts; this gives $O(N^{5/4}/\log N)$, absorbed in the stated bound since $z\le\sqrt N$ and $y\le z$. All estimates are independent of the interval start.
\end{proof}

\begin{theorem}[Two-scale coprime selection]\label{thm:two-scale-selection}
Under the fixed block, reduced-class and boundary hypotheses of Theorem~\ref{thm:degenerate-selection}, let $G$ have order $n\ge2$ and let $U\subseteq V(G)$ have size $m$. Assume $G-U$ is $D$-degenerate, $G[U]$ is $d$-degenerate, and every vertex outside $U$ has at most $B$ neighbors in $U$. Here $D,d,B$ may be zero. A sufficient condition for the same coprime injection conclusion is
\begin{equation}\label{eq:two-scale-threshold}
 N\ge C\left(n\log(D+2)+(D+1)^3+
       (m+(d+1)^2)\log^2(2n)+(B+1)^2\right),
\end{equation}
where $C$ depends only on the fixed block parameters. In particular, for fixed $D$, the sufficient order is linear in $n$ when
\[
 m=O(n/\log^2(2n)),\quad
 d=O(\sqrt n/\log(2n)),\quad B=O(\sqrt n).
\]
\end{theorem}
\begin{proof}
We may take $D,d,B\le n$ by reducing any larger supplied bounds. For a given interval of length $N$, write $L=\log N$. Let $y=A(D+1)$, where $A$ is a sufficiently large fixed constant. In each trimmed prescribed block let $P_j$ be the set of $y$-rough candidates in its reduced class. By Lemma~\ref{lem:interval-linear-sieve} with a fixed exponent $1/2-\varepsilon>1/3$, these sets have size at least $c_0N/R$, where $R=\log(2y)$ and $c_0>0$ is independent of $A,D,N$, provided $N\ge C(D+1)^3$. Also, by the CRT transfer of McNew's estimate in Theorem~\ref{thm:concentrated-coprime-roots}, a common $z\asymp\sqrt N$, $z\le\sqrt N$, gives sets $Q_j$ of $z$-rough candidates in the same classes of size at least $c_1N/L^2$. Enlarging $C$ ensures $z\ge y\ge2$.

First prepare the ordinary pools. Prune the union of the $P_j$ by deleting every label with more than $T=c_0N/(8(D+1)R)$ conflicts within that union. By Lemma~\ref{lem:rough-label-conflicts} the number removed is $O((D+1)N/(yR^2))=O(N/(AR^2))$. Fix $A$ so that this is at most $c_0N/(4R)$; the resulting pools have size at least $3c_0N/(4R)$.

Next prepare the exceptional pools, independently of the ordinary pruning. By Lemma~\ref{lem:rough-label-conflicts}, the total number of conflicts among the $z$-rough candidates is $O(N^{3/2}/L^3)$. By Lemma~\ref{lem:mixed-roughness-conflicts}, the number of ordered conflicts from a $z$-rough candidate to a $y$-rough candidate is $O(N^{3/2}/(L^2R))$. Consequently the number of $z$-rough candidates that have more than $K\sqrt N/L$ conflicts with the union of the $Q_j$, or more than $K\sqrt N/R$ conflicts with the union of the $P_j$, is $O(N/(KL^2))$. Choose the fixed $K$ sufficiently large and discard these exceptional candidates. Each $Q_j$ retains at least $c_1N/(2L^2)$ labels. The two pools need not be disjoint; previously chosen labels will always be excluded separately.

We claim that the following inequalities hold under~\eqref{eq:two-scale-threshold} upon increasing $C$:
\[
 m\le \frac{c_1N}{8L^2},\quad
 dK\frac{\sqrt N}{L}\le \frac{c_1N}{8L^2},\quad
 n\le\frac{c_0N}{8R},\quad
 BK\frac{\sqrt N}{R}\le \frac{c_0N}{8R}.
\]
Indeed, for the first two it is enough to have $N/L^2\ge C_1(m+(d+1)^2)$ for a sufficiently large constant $C_1$; for the third use $R\ll_A\log(D+2)$, and for the fourth take $\sqrt N\ge C_2(B+1)$. If $N_0$ denotes the right side of~\eqref{eq:two-scale-threshold}, then $\log N_0\le O(\log(2n))+\log C$ since $D,d,B,m\le n$. Thus $N_0/(\log N_0)^2\ge C_1(m+(d+1)^2)$ by making $C$ large; $N/(\log N)^2$ increases for $N>e^2$, so the inequality persists at larger orders. This also verifies the cutoff and trimmed-block conditions for all sufficiently large $C$, including bounded $n$.

Process $U$ first, in a $d$-degeneracy ordering of $G[U]$. At most $m-1$ used labels and $dK\sqrt N/L$ conflicting labels are excluded in any exceptional pool, strictly fewer than $c_1N/(2L^2)$. Then process $V(G)\setminus U$ in a $D$-degeneracy ordering of its induced graph. At most $n-1$ used labels, $DT\le c_0N/(8R)$ conflicts from earlier ordinary neighbors, and $BK\sqrt N/R$ conflicts from exceptional neighbors are excluded. Their sum is strictly below $3c_0N/(4R)$. Hence a choice is possible in each prescribed block and class. Every edge is checked at its later endpoint, and all labels are distinct. Empty exceptional or ordinary sets merely omit the corresponding stage. This proves the assertion.
\end{proof}

The two-scale estimate is different from requiring all exceptional representatives to be mutually coprime: it exploits their induced degeneracy and the individual cross-neighbor bound. It also differs from the initial-interval spanning embeddings of Haxell, Pikhurko and Taraz~\cite{uni:Haxell}, since no bipartiteness or separator hypothesis is needed, while the injection permits unused labels and must work in every translate.

\chapter{Prime separation and multipartite intervals}\label{nav:chap:prime-separation}

\section{Simultaneous prime separation and sharp multipartite interval bounds}\label{nav:sec:separation}
\label{sec:interval-multipartite}
Berkove and Brilleslyper~\cite{BerkoveBrilleslyper2022} study complete bipartite subgraphs in coprimality graphs of consecutive integer intervals, in particular spanning complete bipartite subgraphs and the average number of vertices adjacent to all others. S\'ark\"ozy~\cite{Sarkozy1999} investigates complete tripartite subgraphs in coprimality graphs induced by large subsets of $\{1,\ldots,N\}$. Here we seek balanced multipartite subgraphs, not necessarily spanning, uniformly over all starting integers. We also require the coprime representatives to occur in prescribed long subintervals so as to incorporate these cores in connected uniformly prime graphs.

\begin{definition}[Cross-coprime classes and multipartite interval capacity]\label{def:cross-coprime}
Disjoint sets $A_1,\ldots,A_r$ of distinct integers are cross-coprime if $\gcd(x,y)=1$ whenever $x\in A_i$, $y\in A_j$ and $i\ne j$. No coprimality is required within one class. For an interval $I$, let $b_r(I)$ denote the largest integer $t\ge0$ for which $I$ contains $r$ cross-coprime sets each of size $t$; equivalently the interval coprimality graph contains a (not necessarily induced) $K_{t,\ldots,t}$ for $t\ge1$.
\end{definition}

\begin{definition}[Prime-color eligibility]\label{def:prime-eligibility}
Given an interval of length $N$ and a coloring of the odd primes $p<N$ by $r$ colors, an odd label is eligible for color $j$ if every odd prime divisor $p<N$ of the label has color $j$. It may be eligible for more than one color when it has no such prime divisor. Prime separation seeks sufficiently large classes of distinct eligible labels, possibly in prescribed subintervals and reduced residue classes.
\end{definition}

\begin{lemma}[Simultaneous prime separation]\label{lem:sharp-separation}
Fix integers $r\ge2$ and $h\ge1$, and a real number $\kappa>0$. Put $\beta=1-1/r$. There is a constant $c=c(r,h,\kappa)>0$ such that the following holds for all sufficiently large $N$. Let $I$ be any interval of $N$ consecutive positive integers, and let $I_1,\ldots,I_h$ be subintervals of $I$, each of length at least $\kappa N$. Then the odd primes below $N$ can be colored with $r$ colors in such a way that, for each $i\in\{1,\ldots,h\}$ and each color $j$, at least
\[
 c\frac{N}{(\log N)^\beta}
\]
labels $x\in I_i$ satisfy $x\equiv1\pmod4$ and every odd prime $p<N$ dividing $x$ has color $j$.
\end{lemma}
\begin{proof}
Put $z_0=(\log N)^4$. Color the odd primes up to $z_0$ cyclically with the $r$ colors, in increasing order, and color the remaining odd primes below $N$ independently and uniformly. For each color $j$, the sum of reciprocals of primes of that color up to any $z\le z_0$ is $1/r$ times the sum over all odd primes up to $z$, with an error bounded independently of $z$ and $N$. Indeed, the difference between sums in any two color classes is bounded by a constant, by grouping the decreasing reciprocals into consecutive blocks of $r$ terms and telescoping their within-block differences. Mertens' estimate therefore implies that the product over the odd primes of colors other than $j$ up to $z\le z_0$ is comparable to $(\log(2z))^{-\beta}$. Here and below, products of this form have factors $1-1/p$.

For $z\ge1$ and $z<N$, let $V_j(z)$ denote the random sieve product over odd primes up to $z$ not colored $j$. By independence for primes above $z_0$,
\[
 \mathbb E V_j(z)=V_j(\min(z,z_0))
 \prod_{z_0<p\le z}(1-\beta/p)
 \asymp_r (\log(2z))^{-\beta}.
 \tag{\ref{lem:sharp-separation}a}\label{eq:sep-product}
\]
The last comparison follows by taking logarithms, using the estimate for the sum of reciprocals of primes and the convergence of $\sum_p p^{-2}$. All constants are independent of the starting integer.

Fix $i,j$ and write $A=\{x\in I_i:x\equiv1\pmod4\}$. It consists of $M\asymp_\kappa N$ consecutive terms of a progression of common difference four. Set $Y=M^\delta$, with $\delta$ as in Lemma~\ref{lem:uniform-interval-sieve}; for large $N$ we have $z_0<Y<N$. For $x\in A$, let $w(x)$ be the probability that all its odd prime divisors up to $Y$ have color $j$. The uniform interval sieve, conditional on the colors up to $Y$, followed by~\eqref{eq:sep-product}, gives
\[
 W:=\sum_{x\in A}w(x)\asymp_{r,\kappa} \frac{N}{(\log N)^\beta}.
 \tag{\ref{lem:sharp-separation}b}\label{eq:sep-weight}
\]
For an odd prime $p>Y$, put $W_p=\sum_{x\in A,\ p\mid x}w(x)$. The quotients $x/p$ for $x\in A$ divisible by $p$ form a progression of common difference four, of length $m_p$ with $|m_p-M/p|\le1$. If $m_p=0$ then $W_p=0$. Otherwise, ignore all color conditions for primes greater than $m_p^\delta\le Y$ and apply the upper bound of the uniform interval sieve to these quotients. Since $p>Y$, division by $p$ does not change divisibility by the primes being sieved. Taking expectations as in~\eqref{eq:sep-product} gives
\[
 W_p\ll_r\frac{m_p}{(\log(2m_p))^\beta}
 \ll_r\frac{N/p}{(\log(2N/p))^\beta},\qquad Y<p<N.
 \tag{\ref{lem:sharp-separation}c}\label{eq:sep-multiples}
\]
In the last inequality we used $m_p\le N/p+1$ and the fact that $t/(\log(2t))^\beta$ is comparable, up to an absolute constant for $t\ge1$, to a nondecreasing function.

We claim
\[
 \sum_{Y<p<N}\frac{1}{p(\log(2N/p))^\beta}
 \ll_{r,\kappa}(\log N)^{-\beta}.
 \tag{\ref{lem:sharp-separation}d}\label{eq:sep-prime-sum}
\]
For $Y<p\le\sqrt N$, the logarithmic factor in the denominator is comparable to $(\log N)^\beta$, and the sum of reciprocals in this range is bounded since $\log Y\asymp\log N$. For $\sqrt N<p<N$, put $t=\log(N/p)$. The primes with $0\le t<1$ have reciprocal sum $O(1/\log N)$ by the Chebyshev upper bound $\pi(x)\ll x/\log x$. For $u=1,2,4,\ldots$, group primes with $u\le t<2u$ and $p>\sqrt N$. Partial summation using the same upper bound yields reciprocal sum $O((1+u)/\log N)$ in each group, since its logarithmic interval has length at most $u$ and all primes in it exceed $\sqrt N$. Its contribution to the desired sum is thus $O(u^{1-\beta}/\log N)$. Summing these estimates over the dyadic values $u\le(\log N)/2$ proves~\eqref{eq:sep-prime-sum}, because $1-\beta>0$.

Write $b(x)=\#\{p:Y<p<N,\ p\mid x,\ p\text{ prime}\}$. Equations~\eqref{eq:sep-weight}--\eqref{eq:sep-prime-sum} give
\[
 \sum_{x\in A}w(x)b(x)=\sum_{Y<p<N}W_p\ll_{r,\kappa} W.
\]
Let $X$ be the number of labels in $A$ all of whose odd prime divisors below $N$ have color $j$. The colors above $Y$ are independent of those up to $Y$. Weighted Jensen's inequality for the convex function $t\mapsto r^{-t}$ therefore shows
\[
 \mathbb EX=\sum_{x\in A}w(x)r^{-b(x)}
 \ge W r^{-\sum_xw(x)b(x)/W}
 \gg_{r,\kappa}\frac{N}{(\log N)^\beta}.
\]

To obtain these lower bounds simultaneously, it suffices to control the variance. Changing the color of a single prime $p>z_0$ changes $X$ by at most $\lfloor N/p\rfloor+1$. Exposing the independent colors one at a time gives a Doob martingale for $X$ whose increments are bounded in absolute value by these quantities. Orthogonality of the increments implies
\[
 \operatorname{Var}(X)
 \le\sum_{z_0<p<N}(N/p+1)^2
 \ll N^2/z_0+N.
\]
Chebyshev's inequality now gives $\Pr(X<\mathbb EX/2)=o(1)$, uniformly in the interval and in $i,j$, since $2\beta<2$ and $z_0=(\log N)^4$. The union bound over the fixed $hr$ choices of $i,j$ proves that a single coloring satisfies all the required estimates.
\end{proof}

\begin{theorem}[Sharp balanced multipartite size]\label{thm:sharp-multipartite}
Fix $r\ge2$ and let $b_r(I)$ be the largest integer $t$ for which the coprimality graph on an interval $I$ of $N$ consecutive positive integers contains the complete $r$-partite graph with all parts of size $t$. Uniformly over all such intervals,
\[
 b_r(I)\asymp_r\frac{N}{(\log N)^{1-1/r}}.
\]
More generally, whenever $A_1,\ldots,A_r\subset I$ are disjoint and every pair of labels belonging to different sets is coprime, one has
\[
 \prod_{j=1}^r |A_j|\ll_r\frac{N^r}{(\log N)^{r-1}}.
\]
\end{theorem}
\begin{proof}
For the lower bound apply Lemma~\ref{lem:sharp-separation} with $h=1$ and $I_1=I$. Distinct labels eligible for different colors are coprime: they are odd, and any common prime divisor of two distinct labels in $I$ is smaller than $N$. Choose disjoint sets of $t$ eligible labels per color, where $t$ is the integer part of $cN/(r(\log N)^{1-1/r})$ with $c$ supplied by the lemma. Each color has at least $rt$ eligible labels, so greedy selection produces the required disjoint sets even when some labels are eligible for more than one color.

For the upper bound suppose that the sets $A_j$ are nonempty (otherwise the product inequality is immediate). Each prime $p\le N^\delta$ divides labels in at most one of the sets. Assign it to that set if there is one, and assign it arbitrarily otherwise. A label in $A_j$ then avoids all primes assigned to the other sets. Lemma~\ref{lem:uniform-interval-sieve} with $d=1$ gives
\[
 |A_j|\ll N\prod_{\substack{p\le N^\delta\\p\text{ assigned outside }j}}(1-1/p).
\]
Multiplying the $r$ inequalities counts each prime factor exactly $r-1$ times. Mertens' product estimate yields the stated product bound, which also supplies the upper bound on $b_r(I)$.
\end{proof}

\begin{corollary}[Simultaneous separation in fixed reduced classes]\label{cor:sep-residue}
In Lemma~\ref{lem:sharp-separation}, replace the condition $x\equiv1\pmod4$ for block $I_i$ by any fixed reduced class $x\equiv a_i\pmod{d_i}$, where $d_i$ is even. The same estimate holds, with constants also depending on the finitely many moduli and classes.
\end{corollary}
\begin{proof}
Use the same coloring and proof as in Lemma~\ref{lem:sharp-separation}. The set $A$ now consists of $M=|I_i|/d_i+O(1)\asymp N$ terms of a progression of difference $d_i$. Primes dividing $d_i$ divide none of these labels, so omit them in each sieve product. Omitting a fixed finite set of primes changes the comparisons in~\eqref{eq:sep-product} by at most fixed factors. For $p>Y=M^\delta$, eventually $p\nmid d_i$, and the quotients of multiples of $p$ in $A$ form a progression of difference $d_i$, in a reduced class modulo $d_i$. Lemma~\ref{lem:uniform-interval-sieve} applies to this progression as well. This gives~\eqref{eq:sep-weight} and~\eqref{eq:sep-multiples} with the same orders. The prime sum, weighted Jensen inequality and variance bound then apply unchanged, and the finite union bound includes every prescribed class and color. Every selected integer is odd because $d_i$ is even and the class is reduced.
\end{proof}

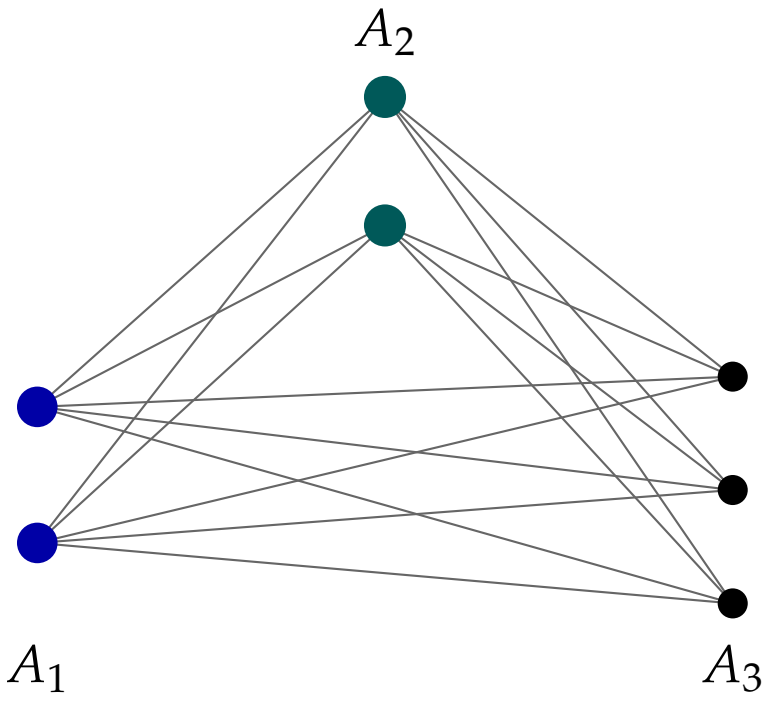
\begin{figure}[!htbp]
\centering
\begin{tikzpicture}[x=1cm,y=1cm,font=\small,dot/.style={circle,fill=black,inner sep=2pt},core/.style={circle,fill=blue!65!black,inner sep=2.7pt},leaf/.style={circle,fill=black!65,inner sep=1.8pt},term/.style={circle,fill=teal!70!black,inner sep=2.8pt},num/.style={circle,draw,fill=white,inner sep=1.5pt,minimum size=5.5mm},numblue/.style={num,draw=blue!70!black,fill=blue!9},numred/.style={num,draw=red!65!black,fill=red!8},boxnode/.style={rectangle,rounded corners=2pt,draw,fill=white,inner sep=3pt},blue/.style={blue!65!black,semithick},light/.style={black!60},red/.style={red!65!black,semithick}]
\coordinate (p0v0) at (0.000,0.450);
\coordinate (p0v1) at (0.000,-0.450);
\coordinate (p1v0) at (2.300,1.650);
\coordinate (p1v1) at (2.300,2.500);
\coordinate (p2v0) at (4.600,0.650);
\coordinate (p2v1) at (4.600,-0.100);
\coordinate (p2v2) at (4.600,-0.850);
\draw[light] (p0v0)--(p1v0);
\draw[light] (p0v0)--(p1v1);
\draw[light] (p0v1)--(p1v0);
\draw[light] (p0v1)--(p1v1);
\draw[light] (p0v0)--(p2v0);
\draw[light] (p0v0)--(p2v1);
\draw[light] (p0v0)--(p2v2);
\draw[light] (p0v1)--(p2v0);
\draw[light] (p0v1)--(p2v1);
\draw[light] (p0v1)--(p2v2);
\draw[light] (p1v0)--(p2v0);
\draw[light] (p1v0)--(p2v1);
\draw[light] (p1v0)--(p2v2);
\draw[light] (p1v1)--(p2v0);
\draw[light] (p1v1)--(p2v1);
\draw[light] (p1v1)--(p2v2);
\node[core] at (p0v0) {};
\node[core] at (p0v1) {};
\node[term] at (p1v0) {};
\node[term] at (p1v1) {};
\node[dot] at (p2v0) {};
\node[dot] at (p2v1) {};
\node[dot] at (p2v2) {};
\node at (0.000,-1.280) {$A_1$};
\node at (2.300,2.930) {$A_2$};
\node at (4.600,-1.280) {$A_3$};
\end{tikzpicture}
\caption[A complete tripartite core $K_{2,2,3}$]{A complete tripartite core $K_{2,2,3}$: each class is independent and every cross-class pair is an edge. This is the graph corresponding to three cross-coprime sets.}
\label{fig:multipartite-core}
\end{figure}

\section{Unequal prime allocations and unbalanced multipartite profiles}\label{nav:sec:weighted-separation}

Berliner, Dean, Hook, Marr, Mbirika and McBee~\cite{BerlinerEtAl2016} study ordinary prime and minimum coprime labelings of complete bipartite graphs using labels from an initial interval beginning at one. Here the starting point is arbitrary, and we seek uniform estimates for nonspanning cores that can subsequently be extended to connected uniformly prime graphs. The prime-partition viewpoint in~\cite[Section 3]{BerlinerEtAl2016} also suggests organizing the two sides by allowable sets of primes. The equal-color separation lemma gives the optimum balanced part sizes, but it does not use the sizes of unequal color classes. We now allow different proportions of the small primes to be assigned to different colors. The boundary weights require special care: the prime sum controlling a symmetric random allocation of all larger primes grows when a weight approaches zero. Allocating the very largest primes to one exceptional color resolves that difficulty whenever the other weights stay bounded away from zero.

\begin{definition}[Weighted prime allocation]\label{def:weighted-allocation}
A prime-allocation weight vector is $(\theta_1,\ldots,\theta_r)$ with $\theta_j\ge0$ and $\sum_j\theta_j=1$. A coloring with bounded counting discrepancy assigns each color $j$ to $k\theta_j+O_r(1)$ of the first $k$ odd primes, for every $k$. The weights specify target prime proportions, not the proportions of eligible integer labels.
\end{definition}

\begin{lemma}[Discrepancy-controlled prime allocation]\label{lem:prime-discrepancy}
Let $r\ge2$ and let $\theta_1,\ldots,\theta_r\ge0$ have sum one. The odd primes can be colored in increasing order so that the number of primes of color $j$ among the first $k$ odd primes differs from $k\theta_j$ by at most $r$. For this coloring, uniformly in the weights,
\[
 \sum_{U<p\le V,\ p\text{ of color }j}\frac1p
 =\theta_j\sum_{U<p\le V,\ p\text{ odd}}\frac1p+O_r(1/U)
 \qquad(2\le U\le V).
\]
In particular, the product over odd primes up to $z$ of colors other than $j$ is comparable to $(\log(2z))^{-(1-\theta_j)}$, with constants depending only on $r$.
\end{lemma}
\begin{proof}
If $c_j(k)$ primes have received color $j$ after $k$ steps, maintain the deficits $k\theta_j-c_j(k)$, initially zero. Add $\theta_j$ to each deficit and choose a color having positive resulting deficit, which exists since the sum is now one. Assign the next prime that color, subtracting one from its deficit. Inductively all deficits remain greater than $-1$ and have sum zero, so each is less than $r-1$. This proves the count bound. Summation by parts against the decreasing reciprocals of successive primes then bounds the discrepancy of the reciprocal sums on $(U,V]$ by $O_r(1/U)$. Taking logarithms of the products, using $\log(1-1/p)=-1/p+O(1/p^2)$ and Mertens' theorem, proves the last assertion.
\end{proof}

\begin{figure}[htbp]
\centering
\begin{tikzpicture}[font=\small,block/.style={draw,rounded corners=2pt,minimum height=1.05cm,align=center}]
\node[block,fill=blue!7,minimum width=3.2cm] (small) at (0,0) {$p\le Y$\\weighted allocation};
\node[block,fill=green!7,minimum width=3.7cm] (middle) at (3.8,0) {$Y<p\le N^{1-a}$\\independent colors};
\node[block,fill=orange!12,minimum width=3.2cm] (tail) at (7.55,0) {$N^{1-a}<p<N$\\exceptional color $j_0$};
\draw[->,thick] (small.east)--(middle.west);
\draw[->,thick] (middle.east)--(tail.west);
\node[align=center,anchor=north] at (3.8,-.85) {Bounded average number\\of intermediate divisors\\even if $\theta_{j_0}=0$.};
\node[align=center,anchor=north] at (7.65,-.85) {Other colors lose\\only an $O_\eta(a^\eta)$\\fraction asymptotically.};
\end{tikzpicture}
\caption[Tail allocation for weighted prime separation]{The tail allocation in Theorem~\ref{thm:weighted-separation}. The largest primes receive one distinguished color; the other colors have weights at least $\eta$ and can absorb their loss. This removes the endpoint loss for the exceptional color.}
\label{fig:tail-allocation}
\end{figure}
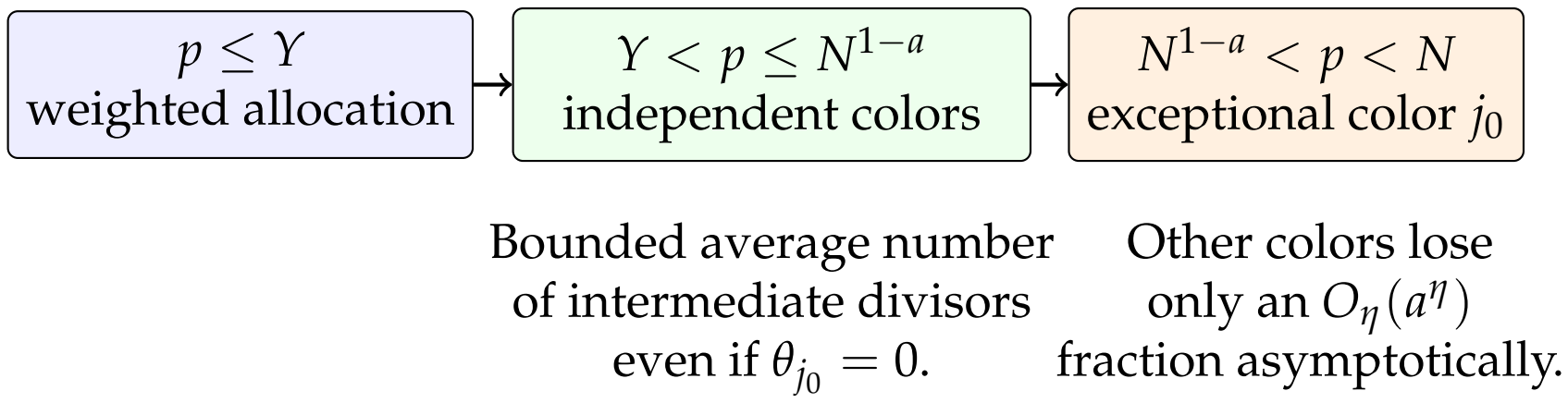

\begin{theorem}[Weighted simultaneous prime separation]\label{thm:weighted-separation}
Fix $r\ge2$, a positive integer $h$, $\kappa>0$, and $h$ reduced residue classes $a_i\bmod d_i$ with $d_i$ even. Let $I$ be any interval of $N$ consecutive positive integers and $I_1,\ldots,I_h\subseteq I$ subintervals of lengths at least $\kappa N$. Given arbitrary nonnegative weights $\theta_1,\ldots,\theta_r$ with sum one, put $U_N=1+\log\log N$ and interpret $1/\theta_j=+\infty$ if $\theta_j=0$.

There exist positive constants $c,C$ independent of the weights, $N$ and the starting integer such that for sufficiently large $N$ one can color the odd primes below $N$ with $r$ colors so that for every block $I_i$ and color $j$ at least
\[
 c\frac{N}{(\log N)^{1-\theta_j}}
 \exp\!\left(-C\min\{U_N,1/\theta_j\}\right)
 \tag{\ref{thm:weighted-separation}a}\label{eq:weighted-uniform-loss}
\]
labels in the prescribed class in $I_i$ have every odd prime divisor below $N$ of color $j$.

If all but at most one of the weights are at least a fixed $\eta>0$, there is a coloring with the stronger lower bound
\[
 c_\eta\frac{N}{(\log N)^{1-\theta_j}}
 \tag{\ref{thm:weighted-separation}b}\label{eq:weighted-one-exception}
\]
simultaneously for every $i,j$. In particular, (\ref{thm:weighted-separation}b) holds for $r=2$ with arbitrary nonnegative weights, since at least one weight is at least $1/2$.
\end{theorem}
\begin{proof}
Write $\beta_j=1-\theta_j$. Let $\delta>0$ be as in Lemma~\ref{lem:uniform-interval-sieve}, decreasing it if necessary, and put $Y=N^{\delta/2}$. Color the odd primes at most $Y$ according to Lemma~\ref{lem:prime-discrepancy}. Fix a block and color, let $A$ be the progression of its labels in the specified reduced class, and let $A_j$ consist of those labels whose odd prime divisors at most $Y$ all have color $j$. We have $|A|=M\asymp N$. The product estimate in Lemma~\ref{lem:prime-discrepancy}, with the finitely many primes dividing the modulus omitted, and the uniform interval sieve give
\[
 |A_j|\asymp\frac{N}{(\log N)^{\beta_j}}.
 \tag{\ref{thm:weighted-separation}c}\label{eq:weighted-base}
\]
For $p>Y$ the quotients of multiples of $p$ within $A$ form a progression of length $m_p=M/p+O(1)$ with the same common difference. If $m_p>0$, sieve the quotients by the forbidden small primes up to $\min(Y,m_p^\delta)$. Then
\[
 W_{j,p}:=|\{x\in A_j:p\mid x\}|\ll
 \frac{N/p}{(\log(2N/p))^{\beta_j}},\qquad Y<p<N .
 \tag{\ref{thm:weighted-separation}d}\label{eq:weighted-multiple}
\]
Indeed, $\log(2\min(Y,m_p^\delta))\gg\log(2m_p)$ because $m_p\le N$, and $m_p\le N/p+1$. When $m_p=0$ the bound is immediate. These estimates hold with constants independent of the weight, including at $\theta_j=0$.

We record two uniform versions of the prime sum in~\eqref{eq:sep-prime-sum}. For any $0\le\theta\le1$, $\beta=1-\theta$, the full sum satisfies
\[
 (\log N)^\beta
 \sum_{Y<p<N}\frac1{p(\log(2N/p))^\beta}
 \ll \min\{1+\log\log N,1+1/\theta\}.
 \tag{\ref{thm:weighted-separation}e}\label{eq:weighted-prime-sum}
\]
For $p\le\sqrt N$, the logarithmic factor is comparable to $(\log N)^\beta$ and the reciprocal sum is bounded because $Y=N^{\delta/2}$. For $p>\sqrt N$, use dyadic intervals $u\le\log(N/p)<2u$ with $u=1,2,4,\ldots$, together with the range $0\le\log(N/p)<1$. As in~\eqref{eq:sep-prime-sum}, the normalized contribution of a dyadic interval is $O((u/\log N)^\theta)$, and that of the last short range is $O((\log N)^{-\theta})$. There are $O(1+\log\log N)$ terms, and for $\theta>0$ their geometric sum is also $O(1+1/\theta)$. This proves~\eqref{eq:weighted-prime-sum}, with the stated convention at zero. Restricting the same dyadic sum to $\log(N/p)<a\log N$, for any fixed $0<a<1/2$ and $\theta\ge\eta>0$ we obtain
\[
 (\log N)^\beta
 \sum_{N^{1-a}<p<N}\frac1{p(\log(2N/p))^\beta}
 \ll_\eta a^{\eta}+(\log N)^{-\eta}.
 \tag{\ref{thm:weighted-separation}f}\label{eq:weighted-tail}
\]
The geometric-sum constant in this inequality is independent of $a$.

First color the odd primes in $(Y,N)$ independently and uniformly among the $r$ colors. Let $X_j$ count the labels in $A_j$ that satisfy all these conditions. For $x\in A_j$, let $b(x)$ count its distinct prime divisors in $(Y,N)$. Equations~\eqref{eq:weighted-base}--\eqref{eq:weighted-prime-sum} bound the average of $b(x)$ by $O(\min\{U_N,1+1/\theta_j\})$. Jensen's inequality yields
\[
 \mathbb E X_j=\sum_{x\in A_j}r^{-b(x)}
 \ge |A_j|r^{-\sum_{p>Y}W_{j,p}/|A_j|}
 \gg \frac{N}{(\log N)^{\beta_j}}
 \exp\!\left(-C\min\{U_N,1/\theta_j\}\right),
\]
on enlarging the constant. This expectation is at least $cN/(\log N)^{1+C}$ uniformly in all weights. A change in the color of one prime $p>Y$ affects $X_j$ by at most $N/p+1$. The martingale variance argument of Lemma~\ref{lem:sharp-separation} therefore gives $\operatorname{Var}(X_j)\ll N^2/Y+N$, which is $o((\mathbb E X_j)^2)$ uniformly. Chebyshev's inequality and the union bound over the finitely many block-color pairs prove~\eqref{eq:weighted-uniform-loss}.

For the stronger result, let $j_0$ be the exceptional color (or any color if all weights meet the lower bound). Keep the same deterministic small-prime allocation. Choose $a\in(0,1/2)$, depending only on the fixed parameters and $\eta$, sufficiently small, and assign every odd prime in $(N^{1-a},N)$ to color $j_0$, as illustrated in Figure~\ref{fig:tail-allocation}. For $j\ne j_0$, delete from $A_j$ the labels divisible by any prime in that range, and call the remainder $A'_j$. By~\eqref{eq:weighted-multiple} and~\eqref{eq:weighted-tail}, the number deleted is at most
\[
 C_\eta\frac{N}{(\log N)^{\beta_j}}
 \left(a^\eta+(\log N)^{-\eta}\right).
\]
Using the uniform lower bound in~\eqref{eq:weighted-base}, first choose $a$ small enough and then take $N$ sufficiently large so that $|A'_j|\ge|A_j|/2$ for every such $j$ and block. For the exceptional color take $A'_{j_0}=A_{j_0}$ without deletion.

Randomly and independently color only the intermediate primes $Y<p\le N^{1-a}$, uniformly among all colors. Since $\log(2N/p)\ge a\log N$ in this range, the sum of the upper bounds in~\eqref{eq:weighted-multiple} is $O_a(N/(\log N)^{\beta_j})$, using the bounded sum of reciprocals of primes in $(Y,N)$. This estimate is uniform also for $\theta_{j_0}=0$. Thus the average number of intermediate prime divisors over each $A'_j$ is $O_a(1)$. Jensen's inequality gives expected surviving supply $\gg_a |A'_j|\gg_a N/(\log N)^{\beta_j}$ and the same variance estimate gives these bounds simultaneously. Tail primes do not invalidate the exceptional color, and the other colors were already sifted by the entire tail. This proves~\eqref{eq:weighted-one-exception}.
\end{proof}

A label eligible for one color and a distinct label eligible for a different color are necessarily coprime: both labels are odd, and any common odd prime divides their difference, so is smaller than $N$. A label eligible for more than one color can be assigned to only one set. Unequal demands can be accommodated by choosing the smallest required sets first.

\begin{lemma}[Feasibility of logarithmic part sizes]\label{lem:part-size-allocation}
Let $L>1$, $n_1,\ldots,n_r>0$ and $H>0$. There are nonnegative weights $\theta_j$ with sum one such that
\[
 n_j\le H L^{-(1-\theta_j)}\qquad(1\le j\le r)
\]
if and only if for every nonempty subset $J\subseteq\{1,\ldots,r\}$,
\[
 \prod_{j\in J}n_j\le H^{|J|}L^{-(|J|-1)}.
\]
\end{lemma}
\begin{proof}
Multiplication over $J$ proves necessity since $\sum_{j\in J}\theta_j\le1$. For sufficiency set $t_j=\max\{0,1-\log(H/n_j)/\log L\}$. If $J$ is the set of indices with $t_j>0$, the condition for $J$ gives $\sum_jt_j\le1$ (with the sum zero if $J$ is empty). Increase the $t_j$ if necessary to obtain nonnegative weights of sum one. The resulting inequalities follow from their definition.
\end{proof}

\begin{theorem}[Sharp unbalanced biclique profile]\label{thm:unbalanced-biclique}
There exist absolute positive constants $c,C$ such that, for all sufficiently large $N$ and every interval $I$ of $N$ consecutive positive integers, its coprimality graph has the following properties.
\begin{enumerate}
\item If it contains $K_{a,b}$, then $a+b\le N$ and $ab\le C N^2/\log N$.
\item If positive integers $a,b$ satisfy $a+b\le cN$ and $ab\le c^2N^2/\log N$, then it contains a $K_{a,b}$, with all selected labels congruent to $1$ modulo four.
\end{enumerate}
\end{theorem}
\begin{proof}
The upper product bound is Theorem~\ref{thm:sharp-multipartite} for $r=2$. For the lower assertion, let $L=\log N$, $H=cN$. The hypotheses imply the two singleton inequalities and the product inequality of Lemma~\ref{lem:part-size-allocation}. Obtain weights $\theta_1,\theta_2$ as in that lemma. Apply Theorem~\ref{thm:weighted-separation} with one block, two colors, and the reduced class $1\bmod4$. On choosing $c$ sufficiently small, its supply for each color is at least twice the desired part size. Choose the smaller part first, then the larger part outside the selected labels of the smaller one; the supply is sufficient even if the color candidate sets overlap. Cross-part coprimality holds by prime separation.
\end{proof}

Thus for two parts the order and product restrictions are sufficient up to absolute constants, uniformly over all interval translations. The loss-free conclusion also applies to any fixed number of colors when all but one weight stay bounded away from zero; the explicit estimate~\eqref{eq:weighted-uniform-loss} treats arbitrary weights.

\section{Prime-group averaging for several small weights}\label{nav:sec:pattern-averaging}

When two or more prime-allocation weights approach zero, assigning the entire large-prime tail to one color does not remove the loss for all the other colors. Instead of committing to one set of allowed small primes for each such color, we introduce a family of exact prime-group patterns and average the large-prime incidences over that family. We then select disjoint good patterns. In contrast to a single weighted allocation, the averaging allows a strong bound even at several zero weights.

For $x\ge2$ write
\[
 U(x)=\max\{e^e,\log\log(2x)\},\qquad
 \Lambda(x)=\frac{\log U(x)}{\log\log U(x)}.
\]
Thus as $x\to\infty$, $\Lambda(x)\sim\log\log\log x/\log\log\log\log x$.

\begin{theorem}[Pattern-averaged weighted separation]\label{thm:pattern-averaged-separation}
Under the hypotheses of Theorem~\ref{thm:weighted-separation}, with arbitrary nonnegative weights $\theta_1,\ldots,\theta_r$ of sum one, there are constants $c,C>0$ depending only on the fixed parameters such that, uniformly in the weights and the starting integer, for every sufficiently large $N$ the odd primes below $N$ can be colored with $r$ colors in such a way that each prescribed block and color $j$ has at least
\[
 c\frac{N}{(\log N)^{1-\theta_j}}\exp(-C\Lambda(N))
 \tag{\ref{thm:pattern-averaged-separation}a}\label{eq:pattern-averaged-supply}
\]
eligible labels in its prescribed reduced class. Here a label is eligible when all its odd prime divisors below $N$ have that color.
\end{theorem}
\begin{proof}
Put $L=\log N$ and $U=\log L$. For sufficiently large $N$, set
\[
 k=\left\lceil\frac{4\log U}{\log\log U}\right\rceil,
 \quad K=k^2,\quad v=\exp(Bk),\quad Y=N^{1/v},
\]
where a fixed sufficiently large $B$ will be chosen below in terms of $r$ and the other fixed parameters. We have $K=o(U)$ and $\log v=O(k)$, so
\[
 Z_i=Y^{2^{i-K}}\quad(0\le i\le K)
 \quad\text{satisfies}\quad
 \log Z_0=L/(v2^K)=\exp(U-o(U)).
 \tag{\ref{thm:pattern-averaged-separation}b}\label{eq:pattern-averaged-scales}
\]
In particular $Z_0\to\infty$ very rapidly. Form $K$ groups $\mathcal P_i$ consisting of the primes in $(Z_{i-1},Z_i]$ for $1\le i\le K$. By Lemma~\ref{lem:mertens-ratio},
\[
 Q_i:=\prod_{p\in\mathcal P_i}(1-1/p)
      =\tfrac12(1+O(1/\log Z_0)).
 \tag{\ref{thm:pattern-averaged-separation}c}\label{eq:pattern-averaged-group-mass}
\]
All groups contain only odd primes for large $N$, and none of their primes divides any of the fixed moduli. The total reciprocal mass of the groups is $O(K)$; the mass of any $k$ groups is $O(k)$.

Call a color \emph{small-weight} if $\theta_j<1/k$, and write $J_0$ for the set of such colors. Other colors will be called large-weight. If $J_0$ is empty, Theorem~\ref{thm:weighted-separation} already gives~\eqref{eq:pattern-averaged-supply}. Otherwise, for large $N$ not every color is small-weight, since $k>r$ and the weights sum to one. Color all odd primes up to $Z_0$ by Lemma~\ref{lem:prime-discrepancy}, with the original weights.

\medskip
\noindent\emph{Exact patterns for small-weight colors.}
Fix a small-weight color $j$ and one of the prescribed blocks. Let $A$ be the progression of the block labels in its prescribed reduced class modulo $d$, of length $M\asymp N$. For $z\le Y$ let $V_j(z)$ be the sieve product over odd primes up to $z$ not dividing $d$, where the forbidden primes are the primes up to $Z_0$ not colored $j$ and all primes in $(Z_0,Y]$. For each $k$-subset $S$ of $[K]=\{1,\ldots,K\}$, let $A_j(S)$ consist of labels in $A$ using no forbidden background primes up to $Z_0$, avoiding every group outside $S$, and divisible by at least one prime from each group in $S$. These candidate sets are pairwise disjoint as $S$ varies, because their group patterns are exact.

We claim, uniformly in $j$ and $S$,
\[
 |A_j(S)|\asymp M V_j(Y),\qquad
 V_j(Y)\asymp (\log Y)^{-(1-\theta_j)}2^{-K\theta_j}.
 \tag{\ref{thm:pattern-averaged-separation}d}\label{eq:pattern-averaged-base}
\]
For the product assertion, Lemma~\ref{lem:prime-discrepancy} gives $V_j(Z_0)\asymp (\log Z_0)^{-(1-\theta_j)}$, and the full product from $Z_0$ to $Y$ is comparable to $\log Z_0/\log Y=2^{-K}$. To count exact patterns, use inclusion--exclusion over the $k$ group-divisibility requirements and apply Lemma~\ref{lem:level-dependent-sieve} at cutoff $Y=N^{1/v}$ with level $\lfloor M^{3/4}\rfloor$. Since $M\asymp N$, its parameter is at least $v/2$ for sufficiently large $N$, with relative error $O(e^{-v/2})$ and additive error $O(M^{3/4})$, uniformly over all inclusion--exclusion sets. The main terms combine to
\[
 M V_j(Y)\prod_{i\in S}(Q_i^{-1}-1).
\]
This product correction tends uniformly to one by~\eqref{eq:pattern-averaged-group-mass}, since $k/\log Z_0=o(1)$. The summed multiplicative error is at most $O(M V_j(Y)4^ke^{-v/2})=o(M V_j(Y))$: the sum of the sieve products in the inclusion--exclusion is $V_j(Y)\prod_{i\in S}(1+Q_i^{-1})\le 4^k V_j(Y)$ for large $N$. The summed additive error is $O(2^kM^{3/4})=o(M V_j(Y))$, since $V_j(Y)\gg1/\log Y$, $M\asymp N$ and $k=O(\log\log\log N)$. Here $4^ke^{-v/2}\to0$ because $v=e^{Bk}$ for fixed $B>0$. This proves~\eqref{eq:pattern-averaged-base}.

For $p>Y$ let $W_{j,S,p}$ count the terms of $A_j(S)$ divisible by $p$. We shall prove the averaged incidence bound
\[
 \frac{1}{\binom Kk}\sum_{|S|=k}\frac{\sum_{Y<p<N}W_{j,S,p}}{N V_j(Y)}
 \ll k.
 \tag{\ref{thm:pattern-averaged-separation}e}\label{eq:pattern-averaged-incidence}
\]
It is important that the sum is over exact patterns and not over their overlapping allowable-support supersets.

The quotients of the multiples of $p$ in $A$ form a progression of length $M_p=M/p+O(1)$ and common difference $d$. Ignore empty progressions, and write $z=M_p^{1/v}\le Y$. Let $q$ be the number of complete groups $\mathcal P_i$ with upper cutoff $Z_i\le z$. There is at most one group cut by $z$. Division by $p$ preserves the small-prime pattern because $p>Y$. The union of the quotient sets over all $|S|=k$ uses at most $k$ complete groups below $z$; ignore divisibility requirements in the possibly partial group and above $z$. For each exact pattern on the $q$ complete groups with at most $k$ members, the number of possible quotients is $O(M_p V_j(z))$ uniformly. If $z<Z_0$ this is just the uniform sieve upper bound, with no group condition; for $z<2$ the prime set is empty. If $z\ge Z_0$, apply the same inclusion--exclusion to the complete groups at cutoff $z=M_p^{1/v}$ with level $\lfloor M_p^{3/4}\rfloor$. Its parameter is at least $v/2$ uniformly since $M_p\ge Z_0^v$. The possible partially included group costs at most its full inverse product $Q_i^{-1}\le3$. The main product correction is bounded by an absolute constant; the relative multiplicative error is $O(4^k e^{-v/2})=o(1)$. The relative additive error is $O(2^kM_p^{-1/4}\log(2z))=o(1)$ uniformly: $M_p\ge Z_0^v=\exp(L2^{-K})$, $\log(2z)\ll L$, and $K=o(\log L)$. As the original exact pattern sets are disjoint, these upper bounds give
\[
 \sum_{|S|=k}W_{j,S,p}
 \ll M_p V_j(z)\,D(q),\qquad
 D(q)=\sum_{i=0}^k\binom qi ,
 \tag{\ref{thm:pattern-averaged-separation}f}\label{eq:pattern-averaged-union}
\]
with the convention $\binom qi=0$ for $i>q$.

For any sieve subset, $V_j(z)/V_j(Y)$ is at most the full prime inverse-product ratio, hence $\ll \log Y/\log(2z)$. With $M_p=M/p+O(1)$ and $M\asymp N$, for nonempty progressions we have $M_p\ll N/p$ and $\log(2M_p)\asymp\log(2N/p)$, so~\eqref{eq:pattern-averaged-union} gives
\[
 \frac{\sum_{|S|=k}W_{j,S,p}}{N V_j(Y)\binom Kk}
 \ll \frac{1}{p}\frac{L}{\log(2N/p)}
       \frac{D(q)}{\binom Kk}.
 \tag{\ref{thm:pattern-averaged-separation}g}\label{eq:pattern-averaged-normalized}
\]
Here we used $\log(2z)\gg\log(2M_p)/v$ and $\log Y=L/v$. For $Y<p\le\sqrt N$ the logarithmic ratio is bounded, and $D(q)\le D(K)\ll\binom Kk$ because $K=k^2$. The reciprocal sum over this prime range is $O(1+\log v)=O(k)$.

For $p>\sqrt N$ put $u=\log(N/p)$ and group primes into the range $0\le u<1$ and the dyadic bins $2^b\le u<2^{b+1}$ for nonnegative integers $b$. The prime reciprocal sum in a bin is $O(2^b/L)$ (and $O(1/L)$ in the short range), by the Chebyshev upper bound and partial summation as in~\eqref{eq:sep-prime-sum}. This cancels the logarithmic factor in~\eqref{eq:pattern-averaged-normalized}. Since $q$ complete groups require $\log M_p\ge L2^{q-K}$, and $\log M_p\le u+O(1)$, the upper bound for $q$ in bin $b$ has the form
\[
 q_b=\max\{0,\min\{K,K+b-\lfloor\log_2 L\rfloor+C_0\}\}
\]
with a fixed integer $C_0$ large enough. As $b$ increases through the bins, each intermediate value $1,\ldots,K-1$ of $q_b$ is attained at most once, $K$ at most a bounded number of times, and $0$ at most $O(U)$ times; the short range also has $q=0$ for large $N$. Summing~\eqref{eq:pattern-averaged-normalized} over these bins gives a bound of order
\[
 \frac{U}{\binom Kk}
     +\frac{1}{\binom Kk}\sum_{q=0}^K D(q).
\]
By the binomial summation identity,
$\sum_{q=0}^K D(q)=\sum_{i=0}^k\binom{K+1}{i+1}
\ll\binom{K+1}{k+1}$, because $K=k^2$. The ratio of the last binomial coefficient to $\binom Kk$ is $(K+1)/(k+1)=O(k)$. Also $\binom Kk\ge(K/k)^k=k^k\ge U^2$ for sufficiently large $U$ by the chosen value of $k$. Including the primes below $\sqrt N$ proves~\eqref{eq:pattern-averaged-incidence}.

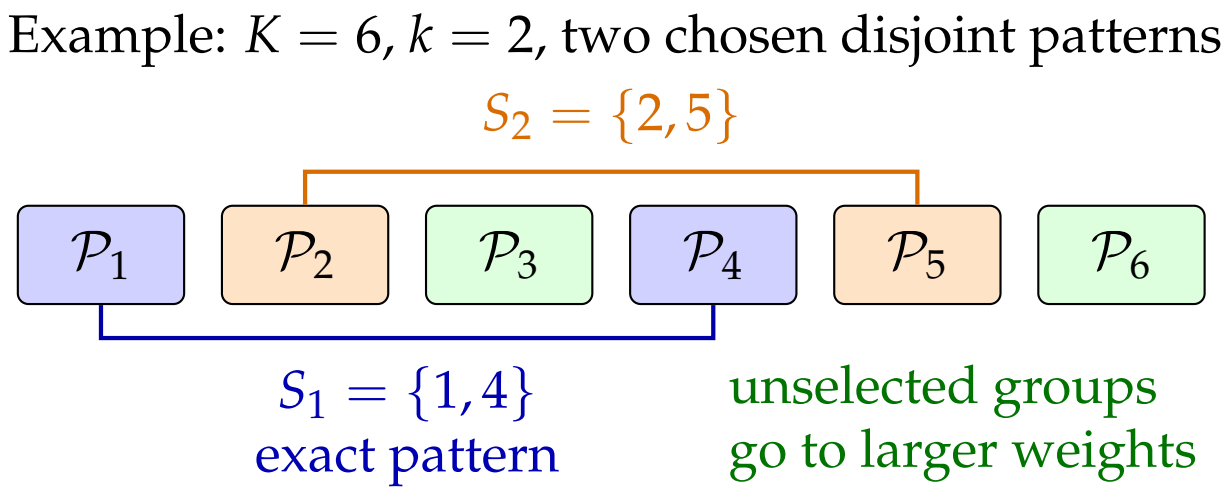
\begin{figure}[htbp]
\centering
\begin{tikzpicture}[font=\small, grp/.style={draw,rounded corners=2pt,minimum width=1.1cm,minimum height=.65cm,align=center}]
\node at (3.4,1.42) {Example: $K=6$, $k=2$, two chosen disjoint patterns};
\foreach \i/\x/\clr in {1/0/blue!18,2/1.35/orange!22,3/2.7/green!13,4/4.05/blue!18,5/5.4/orange!22,6/6.75/green!13}
 {\node[grp,fill=\clr] (g\i) at (\x,0) {$\mathcal P_{\i}$};}
\draw[blue!65!black,thick] (g1.south) -- (g1.south |- 0,-.55) -- (g4.south |- 0,-.55) -- (g4.south);
\node[blue!70!black,anchor=north,align=center] at (2.025,-.60) {$S_1=\{1,4\}$\\exact pattern};
\draw[orange!85!black,thick] (g2.north) -- (g2.north |- 0,.55) -- (g5.north |- 0,.55) -- (g5.north);
\node[orange!85!black,anchor=south] at (3.375,.60) {$S_2=\{2,5\}$};
\node[green!45!black,align=left,anchor=north] at (5.7,-.59) {unselected groups\\go to larger weights};
\end{tikzpicture}
\caption[Disjoint prime-group patterns]{Disjoint good prime-group patterns. The small-weight candidate pool for a chosen pattern uses at least one prime from every selected group and none from the other groups. Averaging the incidence count over all patterns makes it possible to find disjoint good patterns before assigning the larger primes.}
\label{fig:pattern-averaged-allocation}
\end{figure}

\medskip
\noindent\emph{Selecting disjoint good patterns.}
By~\eqref{eq:pattern-averaged-base} and~\eqref{eq:pattern-averaged-incidence}, for each small-weight color the average, over patterns, of the mean number of distinct prime divisors above $Y$ is $O(k)$, in every block. Sum over the fixed number of blocks and use Markov's inequality: for each such color, at least $1-1/(2r)$ of all $k$-subsets have mean at most $C_r k$ in every block. (The constant also depends on the fixed block parameters.) Write $\ell=|J_0|$. Select an ordered tuple of $\ell$ disjoint $k$-subsets uniformly from all such tuples, which exist because $K\ge rk$ for large $N$. Each coordinate is uniform over all $k$-subsets. The union bound shows that there is a tuple in which every chosen pattern is good for its respective color. Denote these patterns by $S_j$, $j\in J_0$. Color all primes in the groups of $S_j$ with color $j$, as in Figure~\ref{fig:pattern-averaged-allocation}.

\medskip
\noindent\emph{Large-weight colors.}
Put $s_0=\sum_{j\in J_0}\theta_j\le r/k$. Color the primes in the remaining groups, in increasing order, among the large-weight colors with proportions $w_j=\theta_j/(1-s_0)$, using the discrepancy rule of Lemma~\ref{lem:prime-discrepancy}. The count and reciprocal-discrepancy argument of that lemma works without change for any ordered subsequence of primes; if there is only one large-weight color, it receives all the remaining group primes. Now all primes up to $Y$ are colored.

For a large-weight color $j$, let $P_j(z)$ be the sieve product over odd primes up to $z$ not colored $j$, omitting primes dividing the fixed modulus. The reciprocal mass of primes of color $j$ in any subinterval of $(2,Y]$ differs from $\theta_j$ times the full reciprocal mass by at most $O_r(k)$. Indeed the discrepancy on the background primes and on the unselected groups is bounded; the selected groups have total mass $O_r(k)$, and on the remaining groups $|w_j-\theta_j|\ll_r1/k$ while their total mass is $O(K)$. The same is true for the forbidden-prime mass with weight $\beta_j=1-\theta_j$, so Mertens' estimate gives
\[
 P_j(Y)\gg (\log Y)^{-\beta_j}e^{-C_r k},
 \qquad
 \frac{P_j(z)}{P_j(Y)}\ll e^{C_r k}
     \left(\frac{\log Y}{\log(2z)}\right)^{\beta_j}
 \quad(1\le z\le Y).
 \tag{\ref{thm:pattern-averaged-separation}h}\label{eq:pattern-averaged-high-product}
\]
Both constants are independent of the weights and the selected patterns. The pool $A_j$ in a given block of labels eligible up to $Y$ has size $\asymp N P_j(Y)$ by the uniform sieve. For $p>Y$ let $W_{j,p}$ count the members of this pool divisible by $p$.

Use the uniform sieve exponent $\delta$ from Lemma~\ref{lem:uniform-interval-sieve}, and let $a=2/(v\delta)$, which is less than $1/2$ for large $N$. For $Y<p\le N^{1-a}$ the quotient progression has length $M_p\gg N^a$, and $Y\le M_p^\delta$ for large $N$ since $aL\to\infty$. The upper sieve gives $W_{j,p}\ll (N/p)P_j(Y)$; summing over these primes gives $O(NP_j(Y)\log v)=O(k N P_j(Y))$.

For $N^{1-a}<p<N$, use $z=\min(Y,M_p^\delta)$ and the ratio in~\eqref{eq:pattern-averaged-high-product}. For nonempty quotient progressions,
\[
 W_{j,p}\ll \frac{N}{p}P_j(Y)e^{C_r k}
      \left(\frac{L/v}{\log(2N/p)}\right)^{\beta_j}.
\]
To bound the ratio, use $\log(2M_p)\asymp\log(2N/p)$; even if $z=Y$, here $\log(2N/p)\le aL+\log2=O(L/v)$, so the inequality still holds on enlarging the constant. The dyadic prime sum in the proof of~\eqref{eq:weighted-tail}, now with variable $a$ and $\theta_j\ge1/k$, yields
\[
 (L/v)^{\beta_j}\sum_{N^{1-a}<p<N}
   \frac1{p(\log(2N/p))^{\beta_j}}
 \ll \frac1v\left(1+\frac1{\theta_j}\right).
 \tag{\ref{thm:pattern-averaged-separation}i}\label{eq:pattern-averaged-high-tail}
\]
In detail, the $0\le u<1$ bin contributes $O(v^{-\beta_j}L^{-\theta_j})=O(1/v)$ since $v\le L$. The other bins with $2^b\le aL$ contribute at most $O(v^{-\beta_j}(aL/L)^{\theta_j}/\theta_j)=O(1/(v\theta_j))$, by summing the geometric progression; the constants are uniform for $0<\theta_j\le1$. This proves~\eqref{eq:pattern-averaged-high-tail}. Choose the constant $B$ in $v=\exp(Bk)$ large enough to dominate the constant in $e^{C_r k}$. Then the tail contribution is $O(NP_j(Y))$. In total the mean number of prime divisors above $Y$ of labels in every large-weight pool is $O(k)$.

\medskip
\noindent\emph{Final random allocation.}
Independently and uniformly color the odd primes $Y<p<N$ among all $r$ colors. For small-weight colors use their chosen exact-pattern pools; for large-weight colors use the pools just constructed. For any such pool $A'$ in any block, the mean number of distinct prime divisors in $(Y,N)$ is $O(k)$. Its size is
\[
 |A'|\gg N(\log N)^{-(1-\theta_j)}e^{-O_r(k)} .
\]
For small weights this follows from~\eqref{eq:pattern-averaged-base} and $K\theta_j\le k$, and for large weights it follows from~\eqref{eq:pattern-averaged-high-product}; in both cases $Y\le N$. By Jensen's inequality, the expected number of labels surviving the random colors is at least $|A'|r^{-O(k)}$. Its variance is at most $O(N^2/Y+N)$ by the bounded-differences argument of Lemma~\ref{lem:sharp-separation}. This is $o((N e^{-Ck}/\log N)^2)$ for every fixed $C$, since $\log Y=L/v=\exp(U-o(U))$. Chebyshev's inequality and the finite union bound give one coloring with every desired supply. Because $k=O(\Lambda(N))$, this is~\eqref{eq:pattern-averaged-supply}.
\end{proof}

The loss $\exp(O(\Lambda(N)))=(\log\log N)^{o(1)}$ is smaller than every positive fixed power of $\log\log N$. The loss-free conclusion of Theorem~\ref{thm:weighted-separation} remains stronger in its applicable cases.

\section{Independent-set allocations for fixed graph templates}\label{sec:fractional-prime-separation}

The allocation for a complete multipartite graph assigns each small prime to a single class. For a general fixed template, a prime may be shared among several mutually nonadjacent classes. This leads to a different logarithmic exponent, determined by fractional rather than integral coloring.

Let $F$ be a fixed simple graph on $[r]=\{1,\ldots,r\}$, $r\ge2$, and let $\mathcal I(F)$ be its family of independent sets, including the empty set. The stable-set polytope is
\[
 \mathcal S(F)=\operatorname{conv}\{\mathbf1_J:J\in\mathcal I(F)\}.
\]
Thus a point $\theta\in\mathcal S(F)$ is the vector of marginal probabilities of membership in a random independent set $J$ of $F$. For a nonnegative weight vector $w$ of total weight one let $a_F(w)=\max_{J\in\mathcal I(F)}\sum_{j\in J}w_j$. For positive integers $n_1,\ldots,n_r$, the blow-up $F(\mathbf n)$ replaces vertex $j$ by an independent set of size $n_j$, with all cross edges precisely between classes corresponding to edges of $F$.

\begin{theorem}[Fractional prime separation]\label{thm:fractional-separation}
Under the fixed block and reduced-class hypotheses of Theorem~\ref{thm:weighted-separation}, replace its weight simplex by $\theta\in\mathcal S(F)$. Uniformly in $\theta$ and the interval start, each odd prime $p<N$ can be assigned an independent set $J_p$ of $F$ so that in each prescribed block and residue class at least
\[
 c_F\frac{N}{(\log N)^{1-\theta_j}}e^{-C_F\Lambda(N)}
 \qquad(1\le j\le r)
\]
labels have $j\in J_p$ for every odd prime $p<N$ dividing the label. If for some fixed $\eta>0$ the vertices with $\theta_j<\eta$ form an independent set in $F$, the stronger simultaneous lower bound
\[
 c_{F,\eta}\frac{N}{(\log N)^{1-\theta_j}}
\]
holds. Constants also depend on the fixed block parameters. Distinct eligible labels for adjacent types of $F$ are coprime.
\end{theorem}
\begin{proof}
Represent $\theta$ by a probability distribution on the finitely many independent sets of $F$. In the discrepancy allocation of Lemma~\ref{lem:prime-discrepancy}, use these sets as the categories and their probabilities as the weights. For each vertex $j$, summing the discrepancies over the categories containing $j$ gives a bounded reciprocal-prime discrepancy from the marginal $\theta_j$, uniformly over the distribution. The constant depends only on $F$. Thus the sieve product for the primes not allowing $j$ is comparable to $(\log(2z))^{-(1-\theta_j)}$ at every cutoff $z$. The same statement holds on any ordered subsequence of primes.

First consider the loss-free assertion. Write $B=\{j:\theta_j<\eta\}$, an independent set, and $\beta_j=1-\theta_j$. Allocate primes up to $Y=N^{\delta/2}$ by the preceding discrepancy rule, with $\delta$ from Lemma~\ref{lem:uniform-interval-sieve}. The pool for type $j$ eligible up to $Y$ in each trimmed block of positive proportional length has size comparable to $N/(\log N)^{\beta_j}$ by that lemma. For the number of pool members divisible by $p>Y$, the quotient-progression argument of~\eqref{eq:weighted-multiple} applies with precisely the same product, giving $O((N/p)/(\log(2N/p))^{\beta_j})$. Assign every prime $N^{1-a}<p<N$ to $B$, for a sufficiently small fixed $a\in(0,1/2)$. For $j\notin B$, the number of eligible labels lost by rejecting these primes is at most
\[
 O_{F,\eta}\left(\frac{N}{(\log N)^{\beta_j}}
 (a^\eta+(\log N)^{-\eta})\right)
\]
by~\eqref{eq:weighted-tail}; hence at least half the pool remains after choosing $a$ and then $N$. For $j\in B$ no tail prime is forbidden. For every pool, the average number of distinct intermediate prime divisors $Y<p\le N^{1-a}$ is bounded: in the quotient upper bound the logarithmic denominator is at least $(a\log N)^{\beta_j}$, and the reciprocal sum over $p>Y$ is bounded. Assign the intermediate primes independently to uniformly random singletons of $F$. A label with $d$ distinct intermediate prime divisors survives for its type with probability $r^{-d}$. Jensen's inequality therefore gives expected supply at least a fixed fraction of the remaining pool size. Changing a prime assignment affects a supply count by at most $N/p+1$; the variance is consequently $O(N^2/Y+N)$ as in the proof of Theorem~\ref{thm:weighted-separation}. This is smaller than the square of the expected supply by a factor tending to zero. The union bound over all block-type pairs proves the loss-free assertion, including the case $B=\varnothing$.

For general marginals, use the parameters $k,K,v,Y,Z_i$ and groups $\mathcal P_i$ of Theorem~\ref{thm:pattern-averaged-separation}. The following details explain why its estimate extends to independent-set assignments, despite their possibly overlapping allowed types.
\begin{enumerate}
\item On the background primes up to $Z_0$, use the discrepancy rule for independent sets. For each small-weight type ($\theta_j<1/k$), define the exact $k$-group patterns exactly as in that theorem, retaining only the labels eligible for $j$ on the background and matching the exact pattern on the groups. The background forbidden-prime product is comparable to $(\log Z_0)^{-\beta_j}$. All group-mass, inclusion--exclusion and quotient-incidence estimates~\eqref{eq:pattern-averaged-base}--\eqref{eq:pattern-averaged-normalized} depend only on this product and on the exact pattern of one type, not on mutual exclusivity of different types on the background. They therefore supply the same pattern sizes and the $O_F(k)$ bound on the mean large-prime incidence averaged over the patterns, in every block.
\item Choose pairwise disjoint good patterns for the small types by the same uniform disjoint-tuple union bound. Assign each selected group to the singleton of its small type. For all remaining groups allocate the primes by the original distribution on independent sets, deleting all small-weight vertices from every assigned set. These remain independent sets, and each large-weight type still has its original marginal on the unselected groups. For a large type the change from the target reciprocal mass on an arbitrary interval of primes up to $Y$ is $O_F(k)$: background and unselected-group discrepancies are bounded, and the total reciprocal mass of the selected groups is $O_F(k)$. Consequently both product bounds~\eqref{eq:pattern-averaged-high-product} hold for its new eligible pool. The argument of~\eqref{eq:pattern-averaged-high-tail}, using $\theta_j\ge1/k$ and choosing the constant $B$ in $v=e^{Bk}$ sufficiently large, bounds its average number of prime divisors above $Y$ by $O_F(k)$. Small types have their selected good exact-pattern pools with the same bound. No pool contains a label violating the already assigned sets.
\item Finally assign the primes above $Y$ independently to uniformly random singletons of $F$. Each candidate pool has size at least $c_FN(\log N)^{-\beta_j}e^{-O_F(k)}$, and its mean number of prime divisors above $Y$ is $O_F(k)$. Jensen's inequality and the variance estimate $O(N^2/Y+N)$ give simultaneously at least $c_FN(\log N)^{-\beta_j}e^{-O_F(k)}$ surviving labels, since $\log Y=\exp(\log\log N-o(\log\log N))$. This is the stated bound by $k=O(\Lambda(N))$.
\end{enumerate}
All labels are odd by their fixed reduced classes of even modulus. A common prime of two distinct labels would be below $N$; if their types were adjacent it would place two adjacent vertices in one independent set $J_p$. This proves cross-coprimality.
\end{proof}

\begin{proposition}[Weighted obstruction for blow-up injections]\label{prop:fractional-blowup-obstruction}
Suppose disjoint nonempty sets $A_1,\ldots,A_r$ of labels in an interval of length $N$ represent a blow-up of $F$ in the coprimality graph, that is, every label in $A_i$ is coprime to every label in $A_j$ when $ij\in E(F)$. Then for each nonnegative $w$ of total weight one,
\[
 \prod_{j=1}^r |A_j|^{w_j}
 \ll_F \frac{N}{(\log(2N))^{1-a_F(w)}}.
\]
The bound is uniform over $w$, the sizes and the starting integer.
\end{proposition}
\begin{proof}
For each prime $p\le N^\delta$, let $J_p$ be the set of types whose label sets contain a multiple of $p$. Cross-coprimality makes $J_p$ independent, including for $p=2$. Apply the upper bound of Lemma~\ref{lem:uniform-interval-sieve} with $d=1$ to each $A_j$, using the primes with $j\notin J_p$. Raise its inequalities to the powers $w_j$ and multiply. The exponent of $1-1/p$ on the right is $1-\sum_{j\in J_p}w_j\ge1-a_F(w)$. Mertens' estimate therefore proves the assertion. The constants in the product are bounded uniformly because $\sum_jw_j=1$ and $0\le1-a_F(w)\le1$.
\end{proof}

\begin{lemma}[Feasibility of blow-up profiles]\label{lem:fractional-profile}
For $L>1$ and positive $n_j,H$, there is a point $\theta\in\mathcal S(F)$ with $n_j\le H L^{-(1-\theta_j)}$ for every $j$ if and only if
\[
 H\ge \left(\prod_{j=1}^r n_j^{w_j}\right)L^{1-a_F(w)}
 \qquad\text{for every } w\ge0,\quad \sum_jw_j=1.
\]
\end{lemma}
\begin{proof}
Necessity follows by weighted multiplication and $w\cdot\theta\le a_F(w)$. For sufficiency set $t_j=\max\{0,1-\log(H/n_j)/\log L\}$. The displayed condition applied to an arbitrary nonnegative weight vector supported on the positive coordinates of $t$, normalized by its total weight if nonzero, gives $w\cdot t\le a_F(w)$ for every normalized nonnegative $w$; any other coordinates of $w$ contribute zero to $w\cdot t$ and can only increase the maximum independent-set weight. Equivalently, by homogeneity, $v\cdot t\le\max_{J\in\mathcal I(F)}v\cdot\mathbf1_J$ for all nonnegative $v$. For a real vector with negative coordinates the maximum on the independent sets equals that for its positive part, since vertices of negative weight can be dropped. As $t\ge0$, the inequality hence holds for all real vectors. The separating hyperplane theorem for the finite convex hull now yields $t\in\mathcal S(F)$, so $\theta=t$ works.
\end{proof}

When $F=K_r$, the independent sets have size at most one and the feasibility bound reduces to the subset-product condition of Lemma~\ref{lem:part-size-allocation}. For general $F$, the extra freedom to share primes within an independent set is essential to the following extension bounds.

\chapter{Prime covering and typical intervals}\label{nav:chap:prime-cover-typical}

\section{Prime-cover obstructions to large chromatic number}\label{nav:sec:prime-cover}
\label{sec:prime-cover-chromatic}
\begin{definition}[Prime-covering function]\label{def:prime-cover}
For $x\ge2$ let $Y(x)$ be the greatest length of an initial interval $\{1,\ldots,Y(x)\}$ that can be covered by one residue class modulo each prime at most $x$. Equivalently, $Y(x)$ is the largest length of an interval of consecutive positive integers each divisible by at least one prime at most $x$: the equivalence follows by the Chinese remainder theorem, shifting the interval if necessary to start with a positive integer. This is the prime-covering form of Jacobsthal's problem, used in the study of large gaps between primes.
\end{definition}

For the ordinary prime-labeling problem, the upper bound $\chi(G)\le\pi(N)+1$ goes back to Seoud and Youssef~\cite{SeoudYoussef1999}, as recalled by Youssef and Elsakhawi~\cite{YoussefElsakhawi2007}, who also determine the clique number of the initial-interval host. The least-prime-divisor coloring used below is the analogous argument on a suitably chosen translated interval.

\begin{proposition}[Prime-cover chromatic obstruction]\label{prop:prime-cover-chromatic}
If $G$ is uniformly prime of order $N$ and $N\le Y(x)$, then
\[
 \omega(G)\le\chi(G)\le\pi(x).
\]
\end{proposition}
\begin{proof}
Choose an interval of $N$ consecutive positive integers in which every label has a prime divisor at most $x$. A prime labeling of $G$ on that interval induces a proper coloring with at most $\pi(x)$ colors: give each vertex the least prime at most $x$ dividing its label. Two vertices assigned the same prime cannot be adjacent. The clique inequality follows.
\end{proof}

Ford, Green, Konyagin, Maynard and Tao~\cite[(1.1)]{FordGreenKonyaginMaynardTao2018} proved that
\[
 Y(x)\gg \frac{x\log x\,\log\log\log x}{\log\log x}
\]
for all sufficiently large $x$. We obtain the following consequence for uniform primality.

\begin{theorem}[Asymptotic chromatic obstruction]\label{thm:asymptotic-clique-obstruction}
Every uniformly prime graph $G$ of sufficiently large order $N$ satisfies
\[
 \chi(G)\ll \frac{N\log\log N}{(\log N)^2\log\log\log N}.
\]
In particular, any uniformly prime graph containing a graph of chromatic number $r\to\infty$ has order
\[
 N\gg r(\log r)^2\frac{\log\log\log r}{\log\log r}.
\]
\end{theorem}
\begin{proof}
Take $x=\lceil C N\log\log N/(\log N\log\log\log N)\rceil$ with a sufficiently large absolute constant $C$. Since $\log x\sim\log N$, $\log\log x\sim\log\log N$ and $\log\log\log x\sim\log\log\log N$, the stated lower bound for $Y(x)$ ensures $Y(x)\ge N$ for all sufficiently large $N$. Apply Proposition~\ref{prop:prime-cover-chromatic} and the prime number theorem, which yields $\pi(x)\ll x/\log x$.

For the second assertion $r\le\chi(G)$. If $N\ge r^2$, the desired lower bound is immediate for large $r$. Otherwise $r\le N<r^2$, and the logarithmic factors at $N$ are comparable to the corresponding factors at $r$. Rearranging the first estimate proves the second.
\end{proof}

\begin{definition}[Minimax coprime-subset function]\label{def:minimax-coprime}
The classical minimax function of Erd\H{o}s and Selfridge~\cite{ErdosSelfridge1971}, denoted here by $c(N)$, is the minimum, over intervals $I$ of $N$ consecutive positive integers, of the largest size of a pairwise coprime subset of $I$. The minimum exists by finite periodicity.
\end{definition}

Erd\H{o}s and Richards~\cite[Theorem~3]{ErdosRichards1977} related it to prime covering, and McNew~\cite[Theorem~2.2]{McNew2020} proved the uniform lower bound below. Proposition~\ref{prop:prime-cover-chromatic} adapts the covering observation to the chromatic number of a uniformly prime graph.

\begin{corollary}\label{cor:uniform-clique-window}
For all sufficiently large $N$,
\[
 \frac{\sqrt N}{\log N}\ll c(N)
 \ll \frac{N\log\log N}{(\log N)^2\log\log\log N}.
\]
\end{corollary}
\begin{proof}
The lower bound is McNew's theorem~\cite[Theorem~2.2]{McNew2020}; it also follows from the stronger prescribed-block statement of Theorem~\ref{thm:concentrated-coprime-roots} by splitting an interval into two comparable subintervals and taking $d_1=d_2=1$. For the upper bound choose the interval from the proof of Theorem~\ref{thm:asymptotic-clique-obstruction}; a pairwise coprime set has distinct chosen small prime divisors and so has at most $\pi(x)$ members.
\end{proof}

A recent preprint~\cite{OpenAIJacobsthal2026} reports the bound $H(k)\ll k^2/(\log\log(3k))^2$ for the general Jacobsthal function $H(k)$ (the guaranteed interval length for avoiding any set of at most $k$ primes). If adopted, it gives $Y(x)+1\ll \pi(x)^2/(\log\log(3\pi(x)))^2$, strengthening the classical upper bound for the prime-cover length. However, an upper bound for covering by a prescribed set of primes does not in itself yield a packing of many mutually coprime integers. We use no result from this preprint in the proofs that follow.

\section{Average and typical coprime subsets}\label{nav:sec:average-coprime}
The preceding section considers the least favorable starting integer. We now consider the maximum size of a pairwise coprime subset for a typical starting residue. 

\begin{definition}[Typical-start coprime-subset function]\label{def:typical-coprime}
For $N\ge3$ put
\[
 \Pi_{\le N}=\prod_{p\le N}p,\qquad F_N(a)=\max\{|S|:S\subseteq[a,a+N-1],\ S\text{ pairwise coprime}\}.
\]
We regard $a$ as uniform among the positive representatives modulo $\Pi_{\le N}$.
\end{definition}

All common prime divisors of distinct interval elements are smaller than $N$, so $F_N$ is periodic in $a$ with period $\Pi_{\le N}$, and the resulting probabilities also equal natural densities of positive starts. In this notation $c(N)=\min_a F_N(a)$. Berkove and Brilleslyper~\cite[Theorem~5]{BerkoveBrilleslyper2022} estimate the average number of central vertices (vertices adjacent to every other vertex) in consecutive-interval coprimality graphs, giving lower bounds for the average largest complete subgraph and smaller bipartition. Such vertices form a clique but need not exhaust a maximum one. The maximum itself has the following two-term asymptotic.

For $2\le y\le N$ write $V(y)=\prod_{p\le y}(1-1/p)$, let $R_y(a)$ count the $y$-rough integers, and let $E_y(a)$ count unordered noncoprime pairs among those integers. For every start,
\begin{equation}\label{eq:avg-sandwich}
 R_y(a)-E_y(a)\le F_N(a)\le R_y(a)+\pi(y).
\end{equation}
For the lower bound delete one endpoint of every conflict that has not already been eliminated. For the upper bound, each nonrough member of a pairwise coprime set can be assigned a distinct prime at most $y$ dividing it.

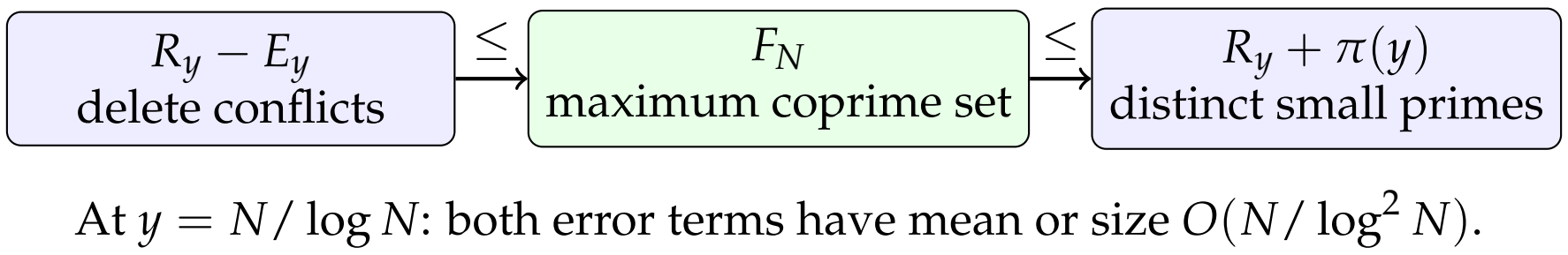
\begin{figure}[htbp]
\centering
\begin{tikzpicture}[font=\small,box/.style={draw,rounded corners=3pt,align=center,minimum width=3.35cm,minimum height=1cm}]
\node[box,fill=blue!7] (lo) at (0,0) {$R_y-E_y$\\delete conflicts};
\node[box,fill=green!9] (mid) at (4.1,0) {$F_N$\\maximum coprime set};
\node[box,fill=blue!7] (hi) at (8.2,0) {$R_y+\pi(y)$\\distinct small primes};
\draw[->,thick] (lo)--node[above] {$\le$} (mid);
\draw[->,thick] (mid)--node[above] {$\le$} (hi);
\node[align=center] at (4.1,-1.05) {At $y=N/\log N$: both error terms have mean or size $O(N/\log^2 N)$.};
\end{tikzpicture}
\caption[The maximum coprime-set sandwich]{A deterministic sandwich for the maximum coprime set; averaging makes both losses small.}
\label{fig:avg-coprime-sandwich}
\end{figure}

\begin{lemma}[Reduced-residue variance]\label{lem:rough-variance}
Let $Q$ be squarefree, $a$ uniform modulo $Q$, and $R$ the number of integers coprime to $Q$ among $a,a+1,\ldots,a+M-1$. With $v=\varphi(Q)/Q$,
\[
 \mathbb ER=Mv,\qquad \operatorname{Var}(R)\le Mv.
\]
\end{lemma}
\begin{proof}
This is the classical reduced-residue variance bound of Hausman and Shapiro~\cite{HausmanShapiro1973}; see also Montgomery and Vaughan~\cite{MontgomeryVaughan1986}. For completeness, the Chinese remainder theorem gives, for two offsets with difference $h$, the joint probability divided by $v^2$ as
\[
 \prod_{p\mid Q}(A_p+B_p\mathbf1_{p\mid h}),\quad
 A_p=\frac{p(p-2)}{(p-1)^2},\quad B_p=\frac p{(p-1)^2}.
\]
Expand the product as $\sum_{d\mid Q}c_d\mathbf1_{d\mid h}$, with $c_d=\prod_{p\mid d}B_p\prod_{p\mid Q,\ p\nmid d}A_p\ge0$. The number of ordered offset pairs with difference divisible by $d$ is $M^2/d+d\{M/d\}(1-\{M/d\})$, where braces denote fractional parts. Since $\sum c_d/d=\prod(A_p+B_p/p)=1$ and $\sum c_d=1/v$, subtraction of $(Mv)^2$ gives
\[
 \operatorname{Var}(R)=v^2\sum_{d\mid Q}c_d d\{M/d\}(1-\{M/d\})
 \le Mv^2\sum_{d\mid Q}c_d=Mv.
\]
\end{proof}

\begin{lemma}[Mean rough-pair conflicts]\label{lem:mean-rough-conflicts}
For $2\le y\le N$,
\[
 \mathbb E E_y\ll\frac{N^2}{y(\log(2y))^3}.
\]
\end{lemma}
\begin{proof}
A conflicting pair has a common prime $p>y$ dividing its difference $h=kp<N$. For fixed offsets with this difference, the probability that both labels are divisible by $p$ and $y$-rough is $p^{-1}V(y)^2\mathfrak S_y(h)$ by the Chinese remainder theorem, where
\[
 \mathfrak S_y(h)=\prod_{q\le y}\frac{1-\nu_q(h)/q}{(1-1/q)^2},
 \qquad
 \nu_q(h)=\begin{cases}1&q\mid h,\\2&q\nmid h.\end{cases}
\]
For odd $h$ this is zero; otherwise the factor at two is two, and, since $p>y$, the remaining factors give
\[
 \mathfrak S_y(kp)\le 2\prod_{\substack{q\mid k\\q>2\text{ prime}}}
                 \left(1+\frac1{q-2}\right).
\]
For $T\ge1$ the sum of the product on the right over $k\le T$ is $O(T)$: expand it over odd squarefree divisors $d$ of $k$, and use the convergent product $\prod_{q>2}(1+1/(q(q-2)))$. There are $N-kp$ offset pairs at distance $kp$. Counting a pair once for each common prime is an upper bound, so
\[
 \mathbb E E_y\ll N^2V(y)^2\sum_{p>y}p^{-2}
 \ll\frac{N^2}{y(\log(2y))^3},
\]
by Mertens' estimate and the prime-counting upper bound (or partial summation).
\end{proof}

\begin{theorem}[Two-term mean and typical clique size]\label{thm:average-coprime}
With $\gamma$ Euler's constant, put
\[
 B(N)=e^{-\gamma}\frac{N}{\log N}
       +e^{-\gamma}\frac{N\log\log N}{(\log N)^2}.
\]
Then
\[
 \frac1{\Pi_{\le N}}\sum_{a=1}^{\Pi_{\le N}}|F_N(a)-B(N)|
 \ll\frac{N}{(\log N)^2}.
\]
In particular the mean of $F_N$ is $B(N)+O(N/(\log N)^2)$, and for each fixed $\varepsilon>0$ the proportion of starts for which $|F_N(a)-B(N)|>\varepsilon N\log\log N/(\log N)^2$ is $O(1/(\varepsilon\log\log N))$.
\end{theorem}
\begin{proof}
Take $y=N/\log N$ for sufficiently large $N$. By Lemma~\ref{lem:rough-variance}, $\mathbb ER_y=NV(y)$ and $\mathbb E|R_y-NV(y)|\le\sqrt{NV(y)}$. Equation~\eqref{eq:avg-sandwich} and Lemma~\ref{lem:mean-rough-conflicts} yield
\[
 \mathbb E|F_N-NV(y)|\le\sqrt{NV(y)}+\mathbb E E_y+\pi(y)
 \ll N/(\log N)^2.
\]
The standard Mertens product estimate $V(y)=e^{-\gamma}/\log y+O(1/(\log y)^2)$ and $\log y=\log N-\log\log N$ imply $NV(y)=B(N)+O(N/(\log N)^2)$. The assertions follow by the triangle inequality and Markov's inequality.
\end{proof}

The first-order typical size is therefore much larger than the prime-cover upper bound for the minimax quantity $c(N)$ in Corollary~\ref{cor:uniform-clique-window}. This does not improve the lower bound for $c(N)$; rare starting residues can govern the minimum.

\begin{theorem}[Typical coprime selection in prescribed blocks]\label{thm:typical-blocks}
Fix $h$, $\kappa>0$ and positive integer moduli $d_1,\ldots,d_h$. In an interval of length $N$, prescribe disjoint blocks of lengths $M_i\ge\kappa N$ at fixed offsets and reduced classes $r_i\bmod d_i$. For a proportion $1-O(1/\log N)$ of starts, there is a single pairwise coprime subset having at least $cN/\log N$ members in the prescribed class in each block. The constants depend only on the fixed parameters, not on the offsets. More precisely, with $y=N/\log N$ there exists a pairwise coprime set with counts $S_i$ in the respective blocks satisfying
\[
 \mathbb E\left|S_i-\frac{M_iV(y)}{\varphi(d_i)}\right|
 \ll\frac{N}{(\log N)^2}\quad(1\le i\le h).
\]
Here starts are averaged modulo any common multiple of $\Pi_{\le N}$ and all $d_i$.
\end{theorem}
\begin{proof}
For large $N$, all primes dividing the fixed moduli are at most $y$. Conditional on the residue of the start modulo $d_i$, the number of labels in the prescribed class in block $i$ is $m_i=M_i/d_i+O(1)$, in a progression with difference $d_i$. Its rough-label count $R_i$ has the same distribution as a reduced-residue count in $m_i$ consecutive positions modulo $\prod_{p\le y,\ p\nmid d_i}p$: division by $d_i$ modulo each of these primes gives a uniform translate by the Chinese remainder theorem. The conditional mean is $m_i V(y)d_i/\varphi(d_i)$ and the conditional variance is at most this mean by Lemma~\ref{lem:rough-variance}. Consequently
\[
 \mathbb E\left|R_i-\frac{M_iV(y)}{\varphi(d_i)}\right|
 \ll\sqrt{N V(y)}+V(y).
\]
Take the union of these rough labels and delete an endpoint of each remaining conflict, using any deterministic deletion order. This gives a pairwise coprime set whose counts satisfy $R_i-E_y\le S_i\le R_i$. The expectation of $E_y$ over the larger period is unchanged. The claimed mean error follows from Lemma~\ref{lem:mean-rough-conflicts}. Each center is at least a fixed positive multiple of $N/\log N$ by Mertens' estimate. Markov's inequality and the union bound over the fixed number of blocks prove the assertion.
\end{proof}

\begin{theorem}[Typical size with prescribed small-prime residues]\label{thm:conditional-typical}
For every $\varepsilon\in(0,1)$ there are constants $\delta,c>0$ such that, for all sufficiently large $N$ and every class of starts modulo $\prod_{p\le N^\delta}p$, the fraction of its lifts modulo $\Pi_{\le N}$ for which
\[
 \left|F_N(a)-e^{-\gamma}\frac{N}{\log N}\right|
       >\varepsilon e^{-\gamma}\frac{N}{\log N}
\]
is at most $2\exp(-c N^\delta/(\log N)^2)$.
\end{theorem}
\begin{proof}
Put $z=N^\delta$ and $y=N/\log N$, with $\delta<1/4$. Fix all the residues modulo primes at most $z$. Corollary~\ref{cor:accurate-interval-sieve}, with $\delta$ taken sufficiently small for the desired accuracy, gives
\[
 R_z=NV(z)(1+O(\varepsilon/10))
\]
uniformly in these residues, with the relative error made at most $\varepsilon/10$ by choosing $\delta$ sufficiently small and then $N$ sufficiently large. For $t=y$ or $t=N$, the remaining prime residues are independent uniform choices by the Chinese remainder theorem, so the conditional mean of $R_t$ is precisely $R_zV(t)/V(z)$. In both cases it differs from $e^{-\gamma}N/\log N$ by at most $\varepsilon e^{-\gamma}N/(4\log N)$ for large $N$.

Changing one prime residue for $p>z$ changes $R_t$ by at most $2(N/p+1)$, since at most two residue classes of interval offsets are affected. Thus the sum of the squares of the bounded-difference constants is $O(N^2/z)$, by $\sum_{m>z}m^{-2}\ll1/z$ and $p\le N$. The bounded-differences inequality for independent variables (equivalently, Azuma--Hoeffding applied to the exposure martingale) bounds either one-sided deviation from the conditional mean by $u$ with probability at most $\exp(-2u^2/\sum b_p^2)$. Taking $u=\varepsilon e^{-\gamma}N/(4\log N)$ gives the stated exponential bound for the union of the lower deviation of $R_N$ and the upper deviation of $R_y$. Indeed $R_N\le F_N$ since no two distinct interval elements can share a prime larger than $N$, while $F_N\le R_y+\pi(y)$ and $\pi(y)=O(N/(\log N)^2)$. This proves the theorem.
\end{proof}

Thus even after fixing an arbitrary pattern of all sufficiently small prime residues, almost all of its completions have a clique of the usual first-order size. A worst-case obstruction must involve the remaining prime residues as well. The conditional result is not a statement that every completion is good.

\chapter{Arithmetic backbone constructions}\label{nav:chap:backbones}

\section{Flexible endpoint orderings}\label{nav:sec:endpoint}
\begin{definition}[Rooted attachment and one-leaf corona]\label{def:corona}
Write $\mathcal C_q=P_q\circ K_1$ for the caterpillar with backbone $z_0,\ldots,z_{q-1}$ and respective leaves $w_0,\ldots,w_{q-1}$. For a rooted tree $(T,t)$, attaching a copy at a vertex means identifying $t$ with that vertex.
\end{definition}

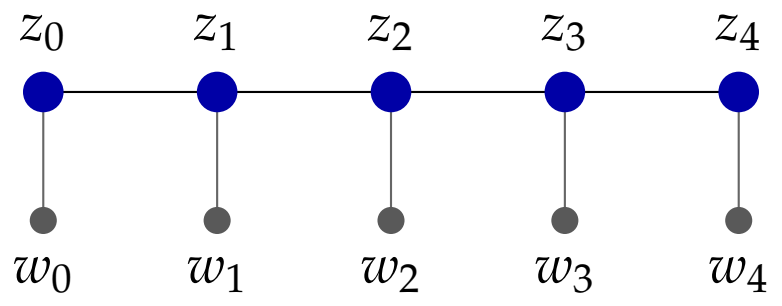
\begin{figure}[!htbp]
\centering
\begin{tikzpicture}[x=1cm,y=1cm,font=\small,dot/.style={circle,fill=black,inner sep=2pt},core/.style={circle,fill=blue!65!black,inner sep=2.7pt},leaf/.style={circle,fill=black!65,inner sep=1.8pt},term/.style={circle,fill=teal!70!black,inner sep=2.8pt},num/.style={circle,draw,fill=white,inner sep=1.5pt,minimum size=5.5mm},numblue/.style={num,draw=blue!70!black,fill=blue!9},numred/.style={num,draw=red!65!black,fill=red!8},boxnode/.style={rectangle,rounded corners=2pt,draw,fill=white,inner sep=3pt},blue/.style={blue!65!black,semithick},light/.style={black!60},red/.style={red!65!black,semithick}]
\coordinate (c0) at (0.000,0.000);
\coordinate (c1) at (1.150,0.000);
\coordinate (c2) at (2.300,0.000);
\coordinate (c3) at (3.450,0.000);
\coordinate (c4) at (4.600,0.000);
\coordinate (cl0) at (0.000,-0.850);
\coordinate (cl1) at (1.150,-0.850);
\coordinate (cl2) at (2.300,-0.850);
\coordinate (cl3) at (3.450,-0.850);
\coordinate (cl4) at (4.600,-0.850);
\draw (c0)--(c1);
\draw (c1)--(c2);
\draw (c2)--(c3);
\draw (c3)--(c4);
\draw[light] (c0)--(cl0);
\draw[light] (c1)--(cl1);
\draw[light] (c2)--(cl2);
\draw[light] (c3)--(cl3);
\draw[light] (c4)--(cl4);
\node[core] at (c0) {};
\node[above=4pt] at (c0) {$z_0$};
\node[core] at (c1) {};
\node[above=4pt] at (c1) {$z_1$};
\node[core] at (c2) {};
\node[above=4pt] at (c2) {$z_2$};
\node[core] at (c3) {};
\node[above=4pt] at (c3) {$z_3$};
\node[core] at (c4) {};
\node[above=4pt] at (c4) {$z_4$};
\node[leaf] at (cl0) {};
\node[below=3pt] at (cl0) {$w_0$};
\node[leaf] at (cl1) {};
\node[below=3pt] at (cl1) {$w_1$};
\node[leaf] at (cl2) {};
\node[below=3pt] at (cl2) {$w_2$};
\node[leaf] at (cl3) {};
\node[below=3pt] at (cl3) {$w_3$};
\node[leaf] at (cl4) {};
\node[below=3pt] at (cl4) {$w_4$};
\end{tikzpicture}
\caption[The rooted path corona $\mathcal C_5$]{The path corona $\mathcal C_5=P_5\circ K_1$, with backbone vertices $z_i$ and leaves $w_i$. A rooted copy identifies a specified vertex with a host vertex.}
\label{fig:path-corona}
\end{figure}

\begin{lemma}\label{lem:flexible-endpoint}
For $q\ge2$ and $1\le t\le q-1$, there is a permutation of $0,\ldots,q-1$ beginning at $0$, ending at $t$, and having successive absolute differences in $\{1,2\}$. It can be chosen with second index $1$ if $t\ge2$, and with penultimate index $t+2$ if $t\le q-3$. Reflection of indices gives the descending-start assertions.
\end{lemma}
\begin{proof}
If $t=q-1$, use the increasing permutation. Otherwise list $0,1,\ldots,t-1$, followed by $t+1,t+3,\ldots$ in increasing order up to $q-1$, and then $t,t+2,\ldots$ in decreasing order starting with its largest member at most $q-1$. These three lists partition the interval. The first transition has difference two, and the second has difference one because the maxima of the two parity classes in $[t,q-1]$ are consecutive. All differences within the lists are one or two. When $t\ge2$, the initial increasing list (or the full increasing permutation if $t=q-1$) begins $0,1$. When $t\le q-3$, the final descending list has at least two members and ends $t+2,t$.
\end{proof}

\section{New infinite families from arithmetic backbones}\label{nav:sec:backbones}\label{cat:sec:arithmetic-backbones}
We extend the block constructions of Section~5 of
Zhang--Li~\cite{tree:ZhangLi2026} from path backbones to much more
flexible graphs. 

\begin{definition}[Uniform pendant-leaf expansion of a backbone]\label{def:backbone}
For a finite simple graph $H$ with ordered vertices
$v_1,\ldots,v_n$, let $H^{(m)}$ be obtained by adjoining $m$
new pendant vertices to every $v_i$. The order of $H^{(m)}$ is
$(m+1)n$. If $H$ is a tree, so is $H^{(m)}$.
\end{definition}

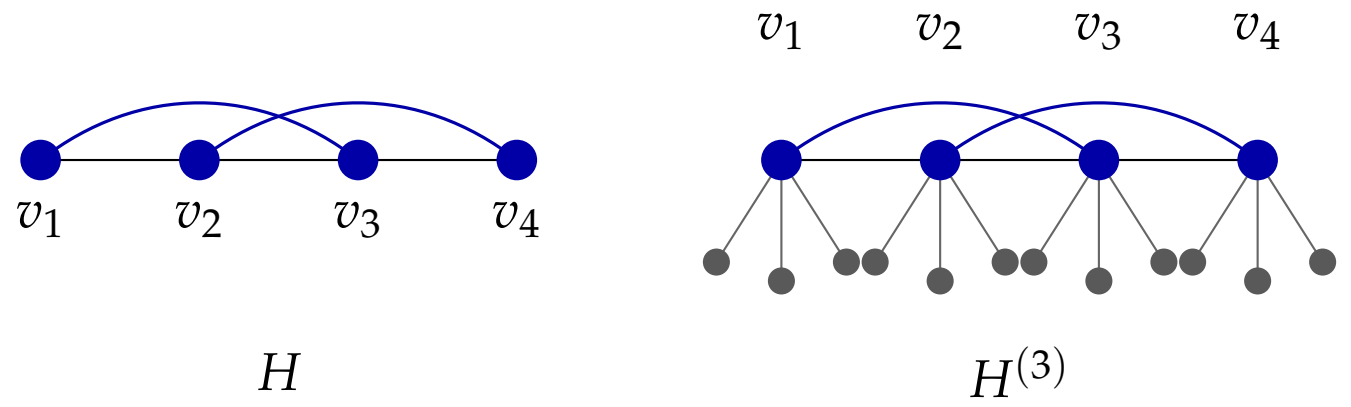
\begin{figure}[!htbp]
\centering
\begin{tikzpicture}[x=1cm,y=1cm,font=\small,dot/.style={circle,fill=black,inner sep=2pt},core/.style={circle,fill=blue!65!black,inner sep=2.7pt},leaf/.style={circle,fill=black!65,inner sep=1.8pt},term/.style={circle,fill=teal!70!black,inner sep=2.8pt},num/.style={circle,draw,fill=white,inner sep=1.5pt,minimum size=5.5mm},numblue/.style={num,draw=blue!70!black,fill=blue!9},numred/.style={num,draw=red!65!black,fill=red!8},boxnode/.style={rectangle,rounded corners=2pt,draw,fill=white,inner sep=3pt},blue/.style={blue!65!black,semithick},light/.style={black!60},red/.style={red!65!black,semithick}]
\coordinate (a0) at (0.000,0.000);
\coordinate (a1) at (1.050,0.000);
\coordinate (a2) at (2.100,0.000);
\coordinate (a3) at (3.150,0.000);
\coordinate (b0) at (4.900,0.000);
\coordinate (b1) at (5.950,0.000);
\coordinate (b2) at (7.000,0.000);
\coordinate (b3) at (8.050,0.000);
\coordinate (bf00) at (4.470,-0.675);
\coordinate (bf01) at (4.900,-0.800);
\coordinate (bf02) at (5.330,-0.675);
\coordinate (bf10) at (5.520,-0.675);
\coordinate (bf11) at (5.950,-0.800);
\coordinate (bf12) at (6.380,-0.675);
\coordinate (bf20) at (6.570,-0.675);
\coordinate (bf21) at (7.000,-0.800);
\coordinate (bf22) at (7.430,-0.675);
\coordinate (bf30) at (7.620,-0.675);
\coordinate (bf31) at (8.050,-0.800);
\coordinate (bf32) at (8.480,-0.675);
\draw (a0)--(a1);
\draw (a1)--(a2);
\draw (a2)--(a3);
\draw[blue] (a0) to[bend left=38] (a2);
\draw[blue] (a1) to[bend left=38] (a3);
\draw (b0)--(b1);
\draw (b1)--(b2);
\draw (b2)--(b3);
\draw[blue] (b0) to[bend left=38] (b2);
\draw[blue] (b1) to[bend left=38] (b3);
\draw[light] (b0)--(bf00);
\draw[light] (b0)--(bf01);
\draw[light] (b0)--(bf02);
\draw[light] (b1)--(bf10);
\draw[light] (b1)--(bf11);
\draw[light] (b1)--(bf12);
\draw[light] (b2)--(bf20);
\draw[light] (b2)--(bf21);
\draw[light] (b2)--(bf22);
\draw[light] (b3)--(bf30);
\draw[light] (b3)--(bf31);
\draw[light] (b3)--(bf32);
\node[core] at (a0) {};
\node[below=4pt] at (a0) {$v_1$};
\node[core] at (a1) {};
\node[below=4pt] at (a1) {$v_2$};
\node[core] at (a2) {};
\node[below=4pt] at (a2) {$v_3$};
\node[core] at (a3) {};
\node[below=4pt] at (a3) {$v_4$};
\node[core] at (b0) {};
\node[above=17pt] at (b0) {$v_1$};
\node[core] at (b1) {};
\node[above=17pt] at (b1) {$v_2$};
\node[core] at (b2) {};
\node[above=17pt] at (b2) {$v_3$};
\node[core] at (b3) {};
\node[above=17pt] at (b3) {$v_4$};
\node[leaf] at (bf00) {};
\node[leaf] at (bf01) {};
\node[leaf] at (bf02) {};
\node[leaf] at (bf10) {};
\node[leaf] at (bf11) {};
\node[leaf] at (bf12) {};
\node[leaf] at (bf20) {};
\node[leaf] at (bf21) {};
\node[leaf] at (bf22) {};
\node[leaf] at (bf30) {};
\node[leaf] at (bf31) {};
\node[leaf] at (bf32) {};
\node at (1.575,-1.400) {$H$};
\node at (6.475,-1.400) {$H^{(3)}$};
\end{tikzpicture}
\caption[Backbone graph and its leaf decoration]{A backbone $H$ with dyadic index differences (left) and its three-leaf decoration $H^{(3)}$ (right). The same operation defines $H^{(m)}$ for arbitrary $m$.}
\label{fig:backbone-decorations}
\end{figure}

\begin{lemma}[Uniform block centers]\label{cat:lem:arithmetic-blocks}
For every integer $A\ge1$ the following hold.
\begin{enumerate}
\item In the block $\{A,A+1\}$, the odd label is coprime
 to the other label.
\item In the block $\{A,A+1,A+2,A+3\}$, there is an odd
 label $c=A+t$ ($t\in\{1,2\}$) coprime to all three other labels.
 The same offset $t$ works in all blocks whose first labels are
 congruent modulo $4$.
\item In the block $\{A,\ldots,A+5\}$, there is a label
 $c=A+t$, $1\le t\le4$, with $\gcd(c,6)=1$; it is coprime
 to every other label in the block. The same offset $t$ works
 in all blocks whose first labels are congruent modulo $6$.
\end{enumerate}
\end{lemma}
\begin{proof}
The first assertion is immediate. For the second, choose the
odd one of $A+1,A+2$. Its differences from the other three
labels are at most $2$, so it is coprime to all of them.
For the third, among $A+1,A+2,A+3,A+4$ there is an integer
congruent to $1$ or $5$ modulo $6$. Its difference from every
other member of the block is at most $4$. Since it is coprime
to $6$, it has no common prime divisor with any of those labels.
The offset is determined by $A$ modulo $6$.
\end{proof}

The single-leaf coronas of triangular, pentagonal and nonagonal snakes were treated by Arockiamary and Vijayalakshmi~\cite[Theorems 3.6--3.8]{ArockiamaryVijayalakshmi2023Snakes}. These constructions are special cases of the following arbitrary-backbone result, which also supplies three-leaf coronas. For general even cycle lengths, their Theorems 3.9--3.10 use a consecutive odd-member construction whose closing-edge condition at even starts must be imposed on $k+1$, not on $k$: for $n=4,k=2$ the assigned closing labels are 3 and 9, and for $n=10,k=2$ they are 3 and 21. These failures concern the displayed constructions, not the existential labelability of the corona graphs.

\begin{theorem}[Power-of-two backbone differences]
\label{cat:thm:binary-backbone}
Let $H$ be any finite simple graph with ordered vertices
$v_1,\ldots,v_n$ such that
\[
 v_iv_j\in E(H)\quad\Longrightarrow\quad
 |i-j|=2^a\quad\text{for some }a\ge0.
\]
Then both $H^{(1)}$ and $H^{(3)}$ are uniformly prime.
In particular, the conclusion holds when $H$ is any tree
satisfying the stated index-difference condition.
\end{theorem}
\begin{proof}
Fix an arbitrary starting label $k\ge1$. For $m\in\{1,3\}$
put $L=m+1$, so $L=2$ or $4$. Partition the required label
interval into consecutive blocks
\[
 B_i=\{k+L(i-1),\ldots,k+Li-1\},\qquad 1\le i\le n.
\]
By Lemma~\ref{cat:lem:arithmetic-blocks}, choose one fixed offset
$t\in\{0,\ldots,L-1\}$ so that
$c_i=k+L(i-1)+t$ is odd and coprime to all other labels
in $B_i$ for every $i$. Assign $c_i$ to $v_i$ and the
remaining labels in $B_i$ to its $m$ pendant vertices.
For any backbone edge $v_iv_j$, the difference of its labels is
\[
 |c_i-c_j|=L|i-j|=2^{a+\log_2 L}.
\]
Any common divisor of $c_i,c_j$ must divide this power of two,
but both centers are odd. Thus $\gcd(c_i,c_j)=1$.
Every pendant edge is coprime by the block choice. The labeling
is bijective and $k$ was arbitrary.
\end{proof}

\begin{definition}[Smooth integers and differences]\label{def:smooth}
For $y\ge2$, a positive integer is $y$-smooth if all its prime factors are at most $y$. For a specified integer modulus $Q$, we also use the notation $Q$-smooth to mean that all prime factors divide $Q$; the intended meaning is determined by whether a cutoff or a modulus is specified. The integer $1$ satisfies both conditions. In particular, a three-smooth difference has the form $2^u3^v$ with $u,v\ge0$.
\end{definition}

\begin{theorem}[Three-smooth backbone differences]
\label{cat:thm:smooth-backbone}
Let $H$ be any finite simple graph with ordered vertices
$v_1,\ldots,v_n$ such that
\[
 v_iv_j\in E(H)\quad\Longrightarrow\quad
 |i-j|=2^a3^b\quad\text{for some }a,b\ge0.
\]
Then $H^{(5)}$ is uniformly prime.
\end{theorem}
\begin{proof}
Fix $k\ge1$ and partition $[k,k+6n-1]$ into the blocks
$B_i=\{k+6(i-1),\ldots,k+6i-1\}$. By
Lemma~\ref{cat:lem:arithmetic-blocks}, there is a fixed offset
$t\in\{1,2,3,4\}$ for which
\[
 c_i=k+6(i-1)+t,\qquad \gcd(c_i,6)=1,
\]
and $c_i$ is coprime to every other label in $B_i$.
Use $c_i$ at $v_i$ and assign the five other block labels to
its pendant vertices. For a backbone edge $v_iv_j$,
\[
 |c_i-c_j|=6\cdot2^a3^b=2^{a+1}3^{b+1}.
\]
Any common prime divisor of $c_i,c_j$ would be $2$ or $3$,
contrary to $\gcd(c_i,6)=1$. Therefore all backbone edges,
as well as all pendant edges, are coprime.
\end{proof}

\subsection{Bandwidth consequences and graphs containing cycles}

Recall that the bandwidth of a finite graph $H$ is
\[
 \operatorname{bw}(H)=\min_{\pi:V(H)\longrightarrow\{1,\ldots,n\}
 \text{ bijective}}\ \max_{uv\in E(H)}|\pi(u)-\pi(v)|,
\]
where the maximum is taken as zero if $H$ has no edges.
The following consequences express the arithmetic-backbone theorems
in terms of a familiar graph invariant.

\begin{corollary}[Small-bandwidth backbones]
\label{cat:cor:bandwidth}
Let $H$ be a finite simple graph. If $\operatorname{bw}(H)\le2$,
then $H^{(1)}$ and $H^{(3)}$ are uniformly prime. If
$\operatorname{bw}(H)\le4$, then $H^{(5)}$ is uniformly prime.
\end{corollary}
\begin{proof}
In an ordering of bandwidth at most two, every edge-index
 difference belongs to $\{1,2\}$, so the power-of-two backbone
 theorem applies. In an ordering of bandwidth at most four,
 every edge-index difference belongs to $\{1,2,3,4\}$;
 all four numbers have the form $2^a3^b$. Apply the
 three-smooth backbone theorem.
\end{proof}

\begin{corollary}[Cycles and ladders]
\label{cat:cor:cycles-ladders}
For every $n\ge3$, both $C_n^{(1)}$ and $C_n^{(3)}$ are
uniformly prime. For every $n\ge2$, the same is true of
$(P_n\square K_2)^{(1)}$ and $(P_n\square K_2)^{(3)}$.
\end{corollary}
\begin{proof}
Number the vertices of $C_n$ in cyclic order using the
sequence of indices consisting of the odd integers from $1$ to
$n$ in increasing order, followed by the even integers from
$n$ to $2$ in decreasing order (omitting indices of the wrong
parity at either end). Consecutive indices in this cyclic
sequence differ by one or two, including the closing pair
$2,1$. Thus $\operatorname{bw}(C_n)\le2$.

For the ladder $P_n\square K_2$, order the vertices by
successive rungs, placing the two vertices of each rung
consecutively. Rung edges have index difference one and
rail edges have index difference two. The previous corollary
applies to both graphs.
\end{proof}

\begin{figure}[!htbp]
\centering
\begin{tikzpicture}[x=1cm,y=1cm,font=\small,dot/.style={circle,fill=black,inner sep=2pt},core/.style={circle,fill=blue!65!black,inner sep=2.7pt},leaf/.style={circle,fill=black!65,inner sep=1.8pt},term/.style={circle,fill=teal!70!black,inner sep=2.8pt},num/.style={circle,draw,fill=white,inner sep=1.5pt,minimum size=5.5mm},numblue/.style={num,draw=blue!70!black,fill=blue!9},numred/.style={num,draw=red!65!black,fill=red!8},boxnode/.style={rectangle,rounded corners=2pt,draw,fill=white,inner sep=3pt},blue/.style={blue!65!black,semithick},light/.style={black!60},red/.style={red!65!black,semithick}]
\coordinate (cy0) at (0.000,1.000);
\coordinate (cy1) at (-0.951,0.309);
\coordinate (cy2) at (-0.588,-0.809);
\coordinate (cy3) at (0.588,-0.809);
\coordinate (cy4) at (0.951,0.309);
\coordinate (cl0) at (0.000,1.600);
\coordinate (cl1) at (-1.522,0.494);
\coordinate (cl2) at (-0.940,-1.294);
\coordinate (cl3) at (0.940,-1.294);
\coordinate (cl4) at (1.522,0.494);
\coordinate (g00) at (3.500,0.000);
\coordinate (f000) at (3.500,-0.700);
\coordinate (g01) at (3.500,1.050);
\coordinate (f010) at (3.500,1.750);
\coordinate (g10) at (4.600,0.000);
\coordinate (f100) at (4.600,-0.700);
\coordinate (g11) at (4.600,1.050);
\coordinate (f110) at (4.600,1.750);
\coordinate (g20) at (5.700,0.000);
\coordinate (f200) at (5.700,-0.700);
\coordinate (g21) at (5.700,1.050);
\coordinate (f210) at (5.700,1.750);
\draw[blue] (cy0)--(cy1);
\draw[blue] (cy1)--(cy2);
\draw[blue] (cy2)--(cy3);
\draw[blue] (cy3)--(cy4);
\draw[blue] (cy4)--(cy0);
\draw (cy0)--(cl0);
\draw (cy1)--(cl1);
\draw (cy2)--(cl2);
\draw (cy3)--(cl3);
\draw (cy4)--(cl4);
\draw[light] (g00)--(f000);
\draw[light] (g01)--(f010);
\draw[blue] (g01)--(g00);
\draw[light] (g10)--(f100);
\draw[blue] (g10)--(g00);
\draw[light] (g11)--(f110);
\draw[blue] (g11)--(g01);
\draw[blue] (g11)--(g10);
\draw[light] (g20)--(f200);
\draw[blue] (g20)--(g10);
\draw[light] (g21)--(f210);
\draw[blue] (g21)--(g11);
\draw[blue] (g21)--(g20);
\node[core] at (cy0) {};
\node[core] at (cy1) {};
\node[core] at (cy2) {};
\node[core] at (cy3) {};
\node[core] at (cy4) {};
\node[leaf] at (cl0) {};
\node[leaf] at (cl1) {};
\node[leaf] at (cl2) {};
\node[leaf] at (cl3) {};
\node[leaf] at (cl4) {};
\node[core] at (g00) {};
\node[leaf] at (f000) {};
\node[core] at (g01) {};
\node[leaf] at (f010) {};
\node[core] at (g10) {};
\node[leaf] at (f100) {};
\node[core] at (g11) {};
\node[leaf] at (f110) {};
\node[core] at (g20) {};
\node[leaf] at (f200) {};
\node[core] at (g21) {};
\node[leaf] at (f210) {};
\node at (0.000,-2.000) {$C_5^{(1)}$};
\node at (4.600,-1.100) {$(P_3\square K_2)^{(1)}$};
\end{tikzpicture}
\caption[Cycle and ladder coronas]{Representative graphs $C_5^{(1)}$ and $(P_3\square K_2)^{(1)}$. The blue vertices form the cycle and ladder backbones; the remaining vertices are pendant leaves.}
\label{fig:cycle-ladder-coronas}
\end{figure}
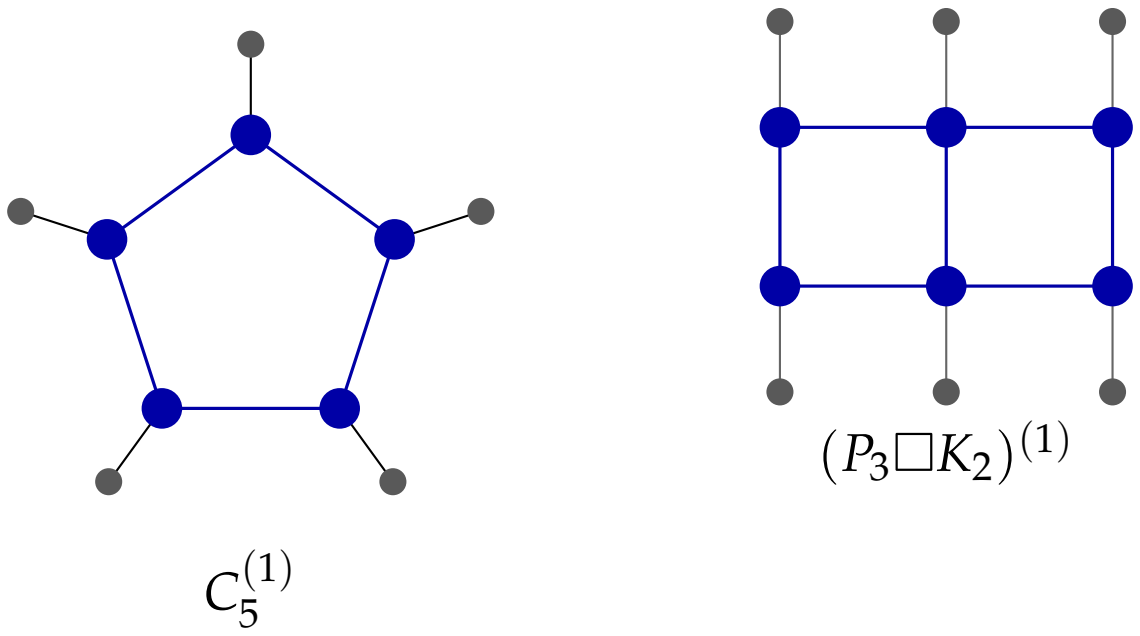

\begin{corollary}[Complete and strip backbones]
\label{cat:cor:complete-strip}
The graph $K_5^{(5)}$ is uniformly prime. More generally,
if $1\le w\le4$ and $n\ge1$, the graph obtained by attaching
five leaves to every vertex of the grid $P_n\square P_w$
is uniformly prime.
\end{corollary}
\begin{proof}
Any ordering of the five vertices of $K_5$ has edge-index
differences at most four. For $P_n\square P_w$, list the
vertices column by column, with the $w$ vertices in each
column consecutive and in the same row order. Edges within
a column have difference one, and edges between consecutive
columns have difference $w\le4$. Hence both backbones have
bandwidth at most four, and Corollary~\ref{cat:cor:bandwidth}
applies.
\end{proof}

\begin{figure}[!htbp]
\centering
\begin{tikzpicture}[x=1cm,y=1cm,font=\small,dot/.style={circle,fill=black,inner sep=2pt},core/.style={circle,fill=blue!65!black,inner sep=2.7pt},leaf/.style={circle,fill=black!65,inner sep=1.8pt},term/.style={circle,fill=teal!70!black,inner sep=2.8pt},num/.style={circle,draw,fill=white,inner sep=1.5pt,minimum size=5.5mm},numblue/.style={num,draw=blue!70!black,fill=blue!9},numred/.style={num,draw=red!65!black,fill=red!8},boxnode/.style={rectangle,rounded corners=2pt,draw,fill=white,inner sep=3pt},blue/.style={blue!65!black,semithick},light/.style={black!60},red/.style={red!65!black,semithick}]
\coordinate (k0) at (0.000,1.100);
\coordinate (k1) at (-1.046,0.340);
\coordinate (k2) at (-0.647,-0.890);
\coordinate (k3) at (0.647,-0.890);
\coordinate (k4) at (1.046,0.340);
\coordinate (kf00) at (0.510,1.901);
\coordinate (kf01) at (0.266,2.012);
\coordinate (kf02) at (0.000,2.050);
\coordinate (kf03) at (-0.266,2.012);
\coordinate (kf04) at (-0.510,1.901);
\coordinate (kf10) at (-1.650,1.073);
\coordinate (kf11) at (-1.831,0.875);
\coordinate (kf12) at (-1.950,0.633);
\coordinate (kf13) at (-1.996,0.369);
\coordinate (kf14) at (-1.966,0.102);
\coordinate (kf20) at (-1.530,-1.238);
\coordinate (kf21) at (-1.398,-1.472);
\coordinate (kf22) at (-1.205,-1.658);
\coordinate (kf23) at (-0.968,-1.784);
\coordinate (kf24) at (-0.705,-1.838);
\coordinate (kf30) at (0.705,-1.838);
\coordinate (kf31) at (0.968,-1.784);
\coordinate (kf32) at (1.205,-1.658);
\coordinate (kf33) at (1.398,-1.472);
\coordinate (kf34) at (1.530,-1.238);
\coordinate (kf40) at (1.966,0.102);
\coordinate (kf41) at (1.996,0.369);
\coordinate (kf42) at (1.950,0.633);
\coordinate (kf43) at (1.831,0.875);
\coordinate (kf44) at (1.650,1.073);
\coordinate (s00) at (4.000,-0.525);
\coordinate (sf000) at (3.536,-1.296);
\coordinate (sf001) at (3.759,-1.392);
\coordinate (sf002) at (4.000,-1.425);
\coordinate (sf003) at (4.241,-1.392);
\coordinate (sf004) at (4.464,-1.296);
\coordinate (s01) at (4.000,0.525);
\coordinate (sf010) at (4.464,1.296);
\coordinate (sf011) at (4.241,1.392);
\coordinate (sf012) at (4.000,1.425);
\coordinate (sf013) at (3.759,1.392);
\coordinate (sf014) at (3.536,1.296);
\coordinate (s10) at (5.350,-0.525);
\coordinate (sf100) at (4.886,-1.296);
\coordinate (sf101) at (5.109,-1.392);
\coordinate (sf102) at (5.350,-1.425);
\coordinate (sf103) at (5.591,-1.392);
\coordinate (sf104) at (5.814,-1.296);
\coordinate (s11) at (5.350,0.525);
\coordinate (sf110) at (5.814,1.296);
\coordinate (sf111) at (5.591,1.392);
\coordinate (sf112) at (5.350,1.425);
\coordinate (sf113) at (5.109,1.392);
\coordinate (sf114) at (4.886,1.296);
\coordinate (s20) at (6.700,-0.525);
\coordinate (sf200) at (6.236,-1.296);
\coordinate (sf201) at (6.459,-1.392);
\coordinate (sf202) at (6.700,-1.425);
\coordinate (sf203) at (6.941,-1.392);
\coordinate (sf204) at (7.164,-1.296);
\coordinate (s21) at (6.700,0.525);
\coordinate (sf210) at (7.164,1.296);
\coordinate (sf211) at (6.941,1.392);
\coordinate (sf212) at (6.700,1.425);
\coordinate (sf213) at (6.459,1.392);
\coordinate (sf214) at (6.236,1.296);
\draw[blue] (k0)--(k1);
\draw[blue] (k0)--(k2);
\draw[blue] (k0)--(k3);
\draw[blue] (k0)--(k4);
\draw[blue] (k1)--(k2);
\draw[blue] (k1)--(k3);
\draw[blue] (k1)--(k4);
\draw[blue] (k2)--(k3);
\draw[blue] (k2)--(k4);
\draw[blue] (k3)--(k4);
\draw[light] (k0)--(kf00);
\draw[light] (k0)--(kf01);
\draw[light] (k0)--(kf02);
\draw[light] (k0)--(kf03);
\draw[light] (k0)--(kf04);
\draw[light] (k1)--(kf10);
\draw[light] (k1)--(kf11);
\draw[light] (k1)--(kf12);
\draw[light] (k1)--(kf13);
\draw[light] (k1)--(kf14);
\draw[light] (k2)--(kf20);
\draw[light] (k2)--(kf21);
\draw[light] (k2)--(kf22);
\draw[light] (k2)--(kf23);
\draw[light] (k2)--(kf24);
\draw[light] (k3)--(kf30);
\draw[light] (k3)--(kf31);
\draw[light] (k3)--(kf32);
\draw[light] (k3)--(kf33);
\draw[light] (k3)--(kf34);
\draw[light] (k4)--(kf40);
\draw[light] (k4)--(kf41);
\draw[light] (k4)--(kf42);
\draw[light] (k4)--(kf43);
\draw[light] (k4)--(kf44);
\draw[light] (s00)--(sf000);
\draw[light] (s00)--(sf001);
\draw[light] (s00)--(sf002);
\draw[light] (s00)--(sf003);
\draw[light] (s00)--(sf004);
\draw[light] (s01)--(sf010);
\draw[light] (s01)--(sf011);
\draw[light] (s01)--(sf012);
\draw[light] (s01)--(sf013);
\draw[light] (s01)--(sf014);
\draw[blue] (s01)--(s00);
\draw[light] (s10)--(sf100);
\draw[light] (s10)--(sf101);
\draw[light] (s10)--(sf102);
\draw[light] (s10)--(sf103);
\draw[light] (s10)--(sf104);
\draw[blue] (s10)--(s00);
\draw[light] (s11)--(sf110);
\draw[light] (s11)--(sf111);
\draw[light] (s11)--(sf112);
\draw[light] (s11)--(sf113);
\draw[light] (s11)--(sf114);
\draw[blue] (s11)--(s01);
\draw[blue] (s11)--(s10);
\draw[light] (s20)--(sf200);
\draw[light] (s20)--(sf201);
\draw[light] (s20)--(sf202);
\draw[light] (s20)--(sf203);
\draw[light] (s20)--(sf204);
\draw[blue] (s20)--(s10);
\draw[light] (s21)--(sf210);
\draw[light] (s21)--(sf211);
\draw[light] (s21)--(sf212);
\draw[light] (s21)--(sf213);
\draw[light] (s21)--(sf214);
\draw[blue] (s21)--(s11);
\draw[blue] (s21)--(s20);
\node[core] at (k0) {};
\node[core] at (k1) {};
\node[core] at (k2) {};
\node[core] at (k3) {};
\node[core] at (k4) {};
\node[leaf] at (kf00) {};
\node[leaf] at (kf01) {};
\node[leaf] at (kf02) {};
\node[leaf] at (kf03) {};
\node[leaf] at (kf04) {};
\node[leaf] at (kf10) {};
\node[leaf] at (kf11) {};
\node[leaf] at (kf12) {};
\node[leaf] at (kf13) {};
\node[leaf] at (kf14) {};
\node[leaf] at (kf20) {};
\node[leaf] at (kf21) {};
\node[leaf] at (kf22) {};
\node[leaf] at (kf23) {};
\node[leaf] at (kf24) {};
\node[leaf] at (kf30) {};
\node[leaf] at (kf31) {};
\node[leaf] at (kf32) {};
\node[leaf] at (kf33) {};
\node[leaf] at (kf34) {};
\node[leaf] at (kf40) {};
\node[leaf] at (kf41) {};
\node[leaf] at (kf42) {};
\node[leaf] at (kf43) {};
\node[leaf] at (kf44) {};
\node[core] at (s00) {};
\node[leaf] at (sf000) {};
\node[leaf] at (sf001) {};
\node[leaf] at (sf002) {};
\node[leaf] at (sf003) {};
\node[leaf] at (sf004) {};
\node[core] at (s01) {};
\node[leaf] at (sf010) {};
\node[leaf] at (sf011) {};
\node[leaf] at (sf012) {};
\node[leaf] at (sf013) {};
\node[leaf] at (sf014) {};
\node[core] at (s10) {};
\node[leaf] at (sf100) {};
\node[leaf] at (sf101) {};
\node[leaf] at (sf102) {};
\node[leaf] at (sf103) {};
\node[leaf] at (sf104) {};
\node[core] at (s11) {};
\node[leaf] at (sf110) {};
\node[leaf] at (sf111) {};
\node[leaf] at (sf112) {};
\node[leaf] at (sf113) {};
\node[leaf] at (sf114) {};
\node[core] at (s20) {};
\node[leaf] at (sf200) {};
\node[leaf] at (sf201) {};
\node[leaf] at (sf202) {};
\node[leaf] at (sf203) {};
\node[leaf] at (sf204) {};
\node[core] at (s21) {};
\node[leaf] at (sf210) {};
\node[leaf] at (sf211) {};
\node[leaf] at (sf212) {};
\node[leaf] at (sf213) {};
\node[leaf] at (sf214) {};
\node at (0.000,-2.250) {$K_5^{(5)}$};
\node at (5.350,-2.000) {$(P_3\square P_2)^{(5)}$};
\end{tikzpicture}
\caption[Five-leaf decorations of complete and strip backbones]{The five-leaf decorations of $K_5$ and $P_3\square P_2$. All five leaves at each core vertex are drawn; these are examples of Corollary~\ref{cat:cor:complete-strip}.}
\label{fig:complete-strip-decorations}
\end{figure}
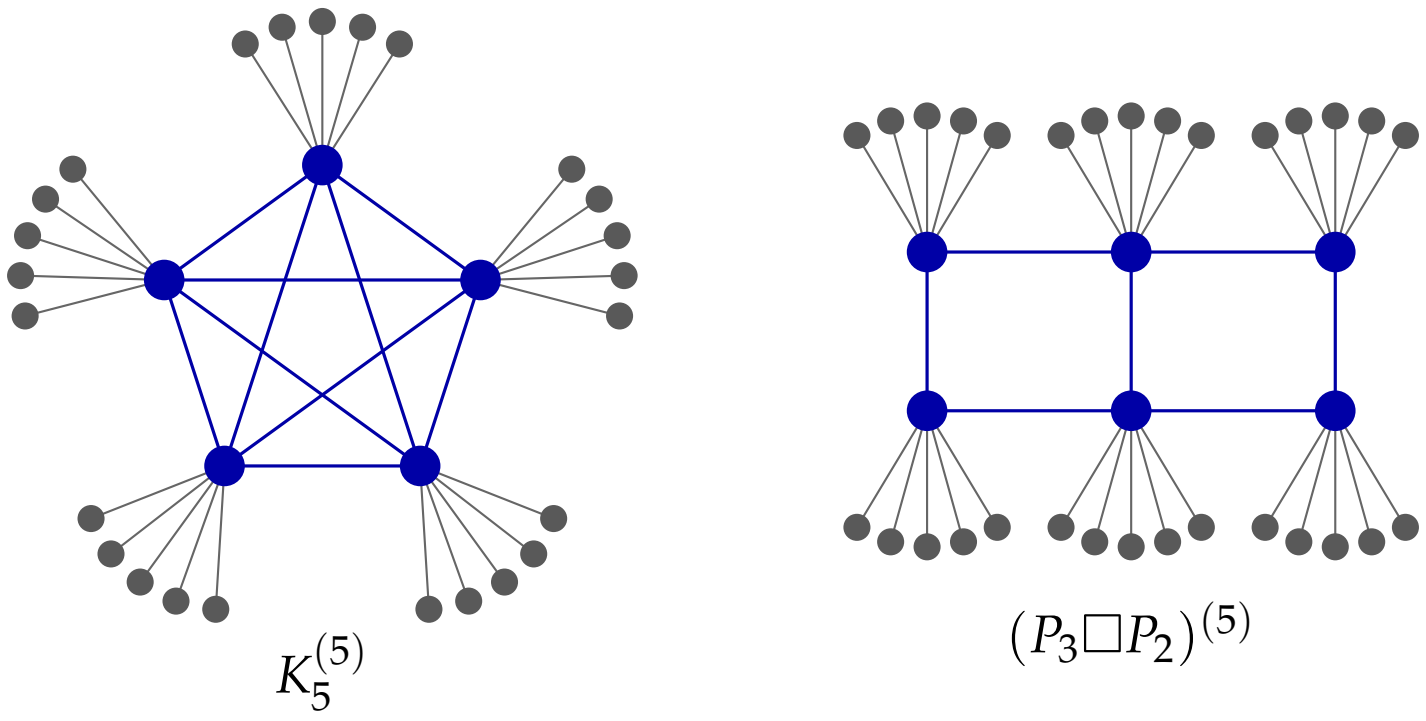

These statements are consequences of the arithmetic-backbone
theorems, not separate independent constructions. They show in
particular that uniformly prime connected graphs can have
arbitrarily many cycles.

\renewcommand{\partroadmap}{%
\label{nav:part:trees}\label{nav:part:families}
  \begin{minipage}{0.83\textwidth}
  \centering
  {\small\sffamily\bfseries\color{CoverTeal} Chapters in this part\par}
  \vspace{8pt}
  \renewcommand{\arraystretch}{1.02}
  \begin{tabular}{@{}>{\color{CoverTeal}\bfseries}r p{0.70\textwidth}@{}}
\ref{nav:chap:clusters} & \hyperref[nav:chap:clusters]{Rooted clusters and diameter bounds} \\[3pt]
\ref{nav:chap:spiders-binary} & \hyperref[nav:chap:spiders-binary]{Spiders and binary trees} \\[3pt]
\ref{nav:chap:caterpillars} & \hyperref[nav:chap:caterpillars]{Uniformly prime caterpillars} \\[3pt]
\ref{nav:chap:unicyclic} & \hyperref[nav:chap:unicyclic]{Basic unicyclic families} \\[3pt]
\ref{nav:chap:grafts} & \hyperref[nav:chap:grafts]{Rooted extensions and branch grafts} \\[3pt]
\ref{nav:chap:pendant-paths} & \hyperref[nav:chap:pendant-paths]{Long pendant paths} \\[3pt]
\ref{nav:chap:cycle-insertion} & \hyperref[nav:chap:cycle-insertion]{Long stems and two-ended cycle insertions} \\[3pt]
\ref{nav:chap:simultaneous-paths} & \hyperref[nav:chap:simultaneous-paths]{Simultaneous structural paths} \\[3pt]
\ref{nav:chap:global-classification} & \hyperref[nav:chap:global-classification]{Short-path absorption and two-leaf classifications} \\[3pt]
\ref{nav:chap:cactus} & \hyperref[nav:chap:cactus]{Three-arm cycles, triangular expansions and cactus graphs} \\[3pt]
  \end{tabular}
  \end{minipage}}
\part{Graph families and constructive methods}

\chapter{Rooted clusters and diameter bounds}\label{nav:chap:clusters}

\section{Rooted attachment clusters}\label{nav:sec:clusters}
\begin{definition}[Rooted attachment clusters]\label{def:cluster}
Let $P=v_1v_2\cdots v_m$ be a path. At some vertices $v_i$, attach a rooted tree by identifying its root with $v_i$. Let $r_i$ denote the number of vertices of the attached rooted tree outside $P$; put $r_i=0$ at an unattached vertex. A \emph{cluster} is a maximal interval $[a,b]$ of indices with $r_i>0$ for every $a\le i\le b$. Its \emph{weight} is $r_a+\cdots+r_b$.
\end{definition}

A cluster of length $t=b-a+1$ and weight $r$ contains $N=t+r$ vertices, counting its $t$ path vertices. Its local graph $H$ has two distinguished boundary vertices $h_1,h_t$, corresponding to $v_a,v_b$.

\begin{figure}[!htbp]
\centering
\begin{tikzpicture}[x=1cm,y=1cm,font=\small,dot/.style={circle,fill=black,inner sep=2pt},core/.style={circle,fill=blue!65!black,inner sep=2.7pt},leaf/.style={circle,fill=black!65,inner sep=1.8pt},term/.style={circle,fill=teal!70!black,inner sep=2.8pt},num/.style={circle,draw,fill=white,inner sep=1.5pt,minimum size=5.5mm},numblue/.style={num,draw=blue!70!black,fill=blue!9},numred/.style={num,draw=red!65!black,fill=red!8},boxnode/.style={rectangle,rounded corners=2pt,draw,fill=white,inner sep=3pt},blue/.style={blue!65!black,semithick},light/.style={black!60},red/.style={red!65!black,semithick}]
\coordinate (p0) at (0.000,0.000);
\coordinate (p1) at (0.820,0.000);
\coordinate (p2) at (1.640,0.000);
\coordinate (p3) at (2.460,0.000);
\coordinate (p4) at (3.280,0.000);
\coordinate (p5) at (4.100,0.000);
\coordinate (p6) at (4.920,0.000);
\coordinate (p7) at (5.740,0.000);
\coordinate (p8) at (6.560,0.000);
\coordinate (p9) at (7.380,0.000);
\coordinate (a) at (0.820,0.800);
\coordinate (b) at (1.640,0.700);
\coordinate (c) at (1.640,1.350);
\coordinate (d0) at (3.750,0.700);
\coordinate (d1) at (4.450,0.700);
\coordinate (d2) at (3.450,1.300);
\coordinate (d3) at (4.050,1.300);
\coordinate (e0) at (6.210,0.600);
\coordinate (e1) at (6.910,0.600);
\coordinate (e2) at (5.860,1.250);
\coordinate (e3) at (6.560,1.250);
\coordinate (e4) at (6.910,1.250);
\draw (p0)--(p1);
\draw (p1)--(p2);
\draw (p2)--(p3);
\draw (p3)--(p4);
\draw (p4)--(p5);
\draw (p5)--(p6);
\draw (p6)--(p7);
\draw (p7)--(p8);
\draw (p8)--(p9);
\draw (p1)--(a);
\draw (p2)--(b);
\draw (b)--(c);
\draw (p5)--(d0);
\draw (p5)--(d1);
\draw (d0)--(d2);
\draw (d0)--(d3);
\draw (p8)--(e0);
\draw (p8)--(e1);
\draw (e0)--(e2);
\draw (e0)--(e3);
\draw (e1)--(e4);
\node[dot] at (p0) {};
\node[core] at (p1) {};
\node[core] at (p2) {};
\node[dot] at (p3) {};
\node[dot] at (p4) {};
\node[core] at (p5) {};
\node[dot] at (p6) {};
\node[dot] at (p7) {};
\node[core] at (p8) {};
\node[term] at (p9) {};
\node[leaf] at (a) {};
\node[leaf] at (b) {};
\node[leaf] at (c) {};
\node[leaf] at (d0) {};
\node[leaf] at (d1) {};
\node[leaf] at (d2) {};
\node[leaf] at (d3) {};
\node[leaf] at (e0) {};
\node[leaf] at (e1) {};
\node[leaf] at (e2) {};
\node[leaf] at (e3) {};
\node[leaf] at (e4) {};
\node at (1.230,-0.550) {weight 3};
\node at (4.100,-0.550) {weight 4};
\node at (6.800,-0.550) {weight 5};
\end{tikzpicture}
\caption[Rooted attachment clusters and a buffer vertex]{A path with clusters of weights three and four separated by unattached vertices. The single-site weight-five configuration at right can use its adjacent unattached vertex as a buffer (teal). Blue vertices are attachment sites.}
\label{fig:attachment-clusters}
\end{figure}
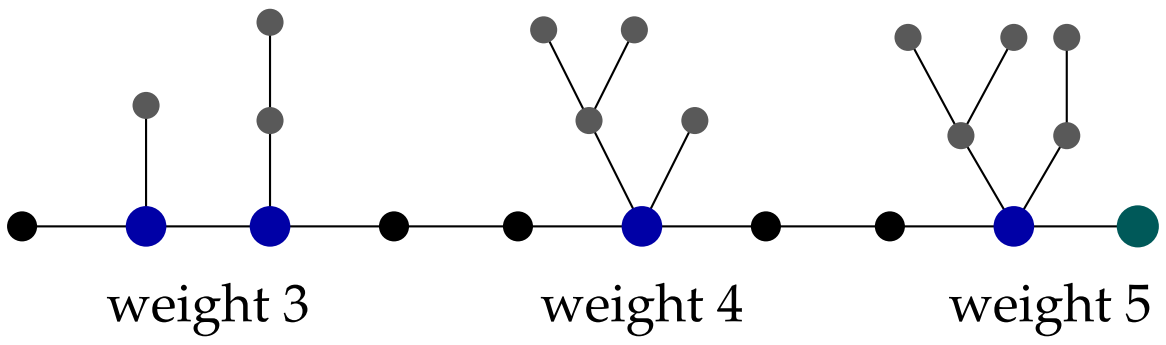

\begin{lemma}[Admissible-block extension]\label{tree:lem:glue}
Let a tree $T$ be obtained by attaching rooted trees to a path $P$.
Suppose the vertices of $P$, together with their off-path attachments,
can be partitioned into consecutive, pairwise disjoint \emph{blocks}
$B_1,\ldots,B_h$ in path order, each containing a nonempty interval
of path vertices and all attachments at those vertices. Each block has
its first and last path vertices $b_i^-$ and $b_i^+$ as distinguished
boundary vertices. Assume that at least one block in every pair of successive blocks is a singleton. Assume also that for every block type occurring in this
partition and every $A\ge1$ there is a bijection $g$ from the block's
vertices to $\{A,\ldots,A+|B_i|-1\}$ with coprime labels on its edges
and with
\[
\gcd(A-1,g(b_i^-))=\gcd(g(b_i^+),A+|B_i|)=1.
\]
Then $T$ is uniformly prime.
\end{lemma}
\begin{proof}
For an arbitrary starting label $k$, label $B_1,\ldots,B_h$ in
path order with consecutive, disjoint integer intervals, applying
its assumed witness at the starting label of each block. Every edge
within a block is coprime. The only edges joining different blocks
are path edges between consecutive blocks. If the left block is a singleton, its label is one less than the first label of the right block's interval, so the right block's first boundary condition applies. If the right block is a singleton, its label is one more than the last label of the left block's interval, so the left block's second boundary condition applies. Two singleton blocks have consecutive labels. Thus all edges are coprime and the labeling is a bijection onto the required interval.
\end{proof}

\section{Finite local verification}\label{nav:sec:local-verification}
For a cluster $H$ of weight $r\le4$, its length satisfies $1\le t\le r$, and hence $N=t+r\le8$. Number its path vertices $0,\ldots,t-1$ and the other vertices $t,\ldots,N-1$. 

\begin{definition}[Local cluster witness]\label{def:local-witness}
With the cluster numbering just specified and start $A\ge1$, a \emph{local witness} is a permutation $\pi$ of $\{0,\ldots,N-1\}$ satisfying
\begin{equation}\label{tree:eq:internal}
\gcd(A+\pi(u),A+\pi(v))=1\qquad(uv\in E(H))
\end{equation}
and
\begin{equation}\label{tree:eq:boundary}
\gcd(A-1,A+\pi(0))=
\gcd(A+\pi(t-1),A+N)=1.
\end{equation}
The first boundary condition is used only when a preceding path vertex exists, and similarly for the second; requiring both is a stronger condition.
\end{definition}

\begin{lemma}[Period reduction]\label{tree:lem:period}
Suppose a local witness is required to have label differences at most $D$ on every edge in \eqref{tree:eq:internal} and \eqref{tree:eq:boundary}. Whether a given permutation is a witness depends only on $A$ modulo the product of the primes at most $D$.
\end{lemma}
\begin{proof}
If $x$ and $y$ are distinct integers, every common prime divisor divides $|x-y|$. Thus, if $|x-y|\le D$, only primes at most $D$ can prevent coprimality. Divisibility by each such prime depends only on $A$ modulo that prime.
\end{proof}

\begin{proposition}[Finite block certificate]\label{tree:prop:certificate}
For every rooted cluster graph of weight $1\le r\le4$ and every integer $A\ge1$, there exists a local witness satisfying \eqref{tree:eq:internal}--\eqref{tree:eq:boundary}. More precisely:
\begin{enumerate}
\item If $r\le3$, a witness exists for which every tested edge difference is at most $4$.
\item If $r=4$ and the cluster has at least two attachment sites, such a witness also exists with all tested differences at most $4$.
\item If $r=4$ and the cluster has one attachment site, a witness exists with all tested differences at most $5$.
\end{enumerate}
\end{proposition}
\begin{proof}
The finite verification is specified as follows. For each $r=1,2,3,4$, enumerate all ordered compositions $(r_1,\ldots,r_t)$ of $r$. For each part $r_i$, enumerate the rooted isomorphism types of trees on $r_i+1$ vertices, taking the distinguished root as path vertex $i$. Join the roots in their given order to form a cluster. For each resulting rooted cluster, enumerate permutations $\pi$ of $\{0,\ldots,N-1\}$ and retain those satisfying \eqref{tree:eq:internal}--\eqref{tree:eq:boundary}, including the stated upper bound on the absolute difference of the two labels on every internal or formal boundary edge.

For $r\le3$, and for $r=4$ with $t\ge2$, perform this test for the positive representatives $A=1,\ldots,6$ with difference bound $4$. For $r=4$ with $t=1$, perform it for $A=1,\ldots,30$ with difference bound $5$. These are equivalent to using representatives beginning at zero, since all tested edge differences have prime support dividing the corresponding period. The resulting exact enumeration gives respectively $1,3,9,28$ rooted configurations of weights $1,2,3,4$. All $13$ configurations of weights at most three pass the six-residue test. All $19$ configurations of weight four with at least two attachment sites pass the six-residue test. All nine configurations of weight four with one attachment site pass the thirty-residue test. Thus the verification consists of
\[
(1+3+9+19)\cdot6+9\cdot30=462
\]
successful residue-class tests.

For a small explicit local witness, take a cluster consisting of one
path vertex and one pendant vertex ($r=1$). For $A=1$, label the
path vertex $1$ and the pendant vertex $2$; the internal edge and
both formal boundary pairs $(0,1)$ and $(1,3)$ have gcd one.
The full finite checks, including larger rooted types, are summarized
below; each entry is a number of successful residue-class tests:
\[
\begin{array}{c|r|r|r}
\text{cluster weight} & \text{configurations} & \text{residues per type}
 & \text{successful tests}\\ \hline
1,2,3 & 13 & 6 & 78\\
4,\ t\ge2 & 19 & 6 & 114\\
4,\ t=1 & 9 & 30 & 270\\ \hline
\text{total} &41& &462
\end{array}
\]
For reproducibility, the accompanying verification script constructs the rooted isomorphism types, performs the permutation tests using integer gcds, and asserts these counts and the existence of a witness in every case. By Lemma~\ref{tree:lem:period}, the six-residue checks cover all integers $A$ when differences are at most four, and the thirty-residue checks cover all $A$ when differences are at most five.
\end{proof}

\begin{theorem}\label{tree:thm:clusters}
Every tree obtained from a path by attaching rooted trees in such a way that each maximal consecutive cluster of attachment sites contains at most four off-path vertices is uniformly prime.
\end{theorem}
\begin{proof}
Partition the path into the stated clusters and the remaining singleton path vertices. Apply Proposition~\ref{tree:prop:certificate} to the clusters; singleton vertices have coprime formal boundary pairs because consecutive integers are coprime. Distinct maximal clusters are separated by at least one singleton, so Lemma~\ref{tree:lem:glue} applies.
\end{proof}

\begin{proposition}[Weight-five multisite certificate]
\label{tree:prop:weightfive}
Let $H$ be a rooted attachment cluster of weight five with at least
 two consecutive attachment sites. For every integer $A\ge1$, there
is a bijection of its vertices onto the consecutive interval
$[A,A+|V(H)|-1]$ such that every internal edge and both formal
boundary edges have coprime endpoints. Moreover, every tested
label difference can be chosen at most six.
\end{proposition}
\begin{proof}
The verification is finite and exact. Enumerate the ordered
compositions $(r_1,\ldots,r_t)$ of five with $t\ge2$, and at each
site enumerate the rooted isomorphism classes of trees on
$r_i+1$ vertices. Joining the roots in path order produces
67 rooted cluster configurations. For each such configuration,
check $A=1,\ldots,30$ and search all permutations of the
consecutive labels for the required internal and boundary gcd
conditions, imposing the difference bound six. All $67\cdot30$
tests admit a witness. Since all tested differences are at most
six, every possible common prime divisor is among $2,3,5$;
therefore the tests depend only on $A\pmod{30}$ and cover every
positive $A$. A reproducible enumeration program is supplied
with the manuscript.
\end{proof}

\begin{theorem}[Separated weight-five clusters]
\label{tree:thm:weightfive}
Let $T$ be a tree obtained by attaching rooted trees to a path.
Suppose every maximal consecutive cluster of attachment sites
has weight at most four, or has weight five and contains at least
two attachment sites. Then $T$ is uniformly prime.
\end{theorem}
\begin{proof}
Use Proposition~\ref{tree:prop:certificate} for clusters of weight
at most four and Proposition~\ref{tree:prop:weightfive} for the
remaining clusters. Partition into these clusters and the remaining singleton path vertices. Both propositions provide the two boundary coprimality conditions for cluster blocks; singleton path vertices satisfy them automatically. The maximal clusters are separated by singleton blocks, so Lemma~\ref{tree:lem:glue} applies.
\end{proof}

\begin{remark}[Limit of the local extension criterion]
The unrestricted weight-five version of
Proposition~\ref{tree:prop:weightfive} is false. Three rooted
six-vertex single-site configurations have no labeling
satisfying both formal boundary conditions when $A=10$
(and likewise when $A=15$). This does not imply that the
corresponding trees fail to be uniformly prime, because the
local criterion is only sufficient and imposes both boundary
conditions even when a particular attachment has fewer.
\end{remark}

\begin{lemma}[One-vertex buffered attachment certificate]
\label{tree:lem:buffer-five}
Let $R$ be a rooted tree with five vertices other than its root $v$.
Adjoin one new vertex $w$ adjacent to $v$, and regard the edge $vw$
as a distinguished path edge. For every integer $A\ge1$, the
resulting seven-vertex tree admits a bijective labeling by
$\{A,\ldots,A+6\}$ such that every internal edge is coprime and
both external boundary pairs are coprime. More precisely, if
$w$ precedes $v$ along the path, the boundary pairs use $w$ and $v$
respectively; if $w$ follows $v$, they use $v$ and $w$ respectively.
In both orientations every internal or formal boundary label
difference can be chosen at most seven.
\end{lemma}
\begin{proof}
There are twenty rooted isomorphism classes of trees on six
vertices (five off-root vertices). For each rooted type, append
$w$ to the left or to the right of $v$ and test the 210 starting
residues $A=1,\ldots,210$. Enumerate the seven label offsets and
require the internal and both formal boundary gcd conditions,
with all tested differences at most seven. The accompanying
exact enumeration checks all $20\cdot2\cdot210=8400$ cases,
with no failures. Every possible common prime divisor of two
labels whose difference is at most seven belongs to
$\{2,3,5,7\}$; hence the existence of such a labeling depends
only on $A\pmod{210}$. The finite test therefore establishes the
assertion for every positive $A$.
\end{proof}

\begin{theorem}[Improved diameter bound]\label{tree:thm:diam-six}
Every tree $T$ of order $n$ satisfying
\[
\operatorname{diam}(T)\ge n-6
\]
is uniformly prime.
\end{theorem}
\begin{proof}
For $n\le6$ the assertion follows from the previously
established uniform primality of trees of order at most six
\cite{tree:ZhangLi2026}. Assume $n\ge7$, and choose a diametral path
$P$ of length $d\ge n-6$. There are at most five vertices
outside $P$.

If there are at most four, apply Theorem~\ref{tree:thm:clusters}.
If there are five and they belong to more than one attachment
cluster, every cluster has weight at most four, so the same
theorem applies. If they form one cluster with at least two
attachment sites, apply Theorem~\ref{tree:thm:weightfive}.

It remains to consider five vertices attached at a single
path vertex $v$. Since $n\ge7$, the path $P$ has at least two
vertices, so $v$ has a neighbor $w$ on $P$. Because $v$ is the
unique attachment site, $w$ has no off-path attachments.
The five off-path vertices, together with $v$, induce a rooted
tree with root $v$, and adjoining $w$ gives exactly the
seven-vertex configuration of Lemma~\ref{tree:lem:buffer-five}.
If $w$ precedes $v$ on $P$, use the left-buffer orientation;
otherwise use the right-buffer orientation. In either case
$\{w,v\}$ is a consecutive interval of path vertices, and
its seven-vertex block is disjoint from all remaining path
vertices and their attachments. All remaining path vertices
are singleton blocks. The two formal boundary conditions in
Lemma~\ref{tree:lem:buffer-five} apply to the preceding and
following blocks whenever those blocks exist. Hence
Lemma~\ref{tree:lem:glue} gives a uniformly prime labeling.
\end{proof}

\chapter{Spiders and binary trees}\label{nav:chap:spiders-binary}

The complete length-two spider classification is Theorem~\ref{tree:thm:classification}. For binary trees, Section~\ref{nav:sec:binary-trees} begins with perfect trees and proceeds to full-tree constructions. The internal-core reduction in Section~\ref{nav:sec:full-binary-core} leads to the spider and double-spider cases; Sections~\ref{nav:sec:three-branch-binary} and~\ref{nav:sec:binary-stems} complete the three-branch case in Theorem~\ref{thm:threecomplete372}. The final section gives general degree and spider obstructions.

\section{Spiders with legs of length two}\label{nav:sec:spiders}
\begin{definition}[Length-two spiders]\label{def:length-two-spider}
For $s\ge1$, let $T_s$ denote the tree with vertex set
$\{c,u_1,\ldots,u_s,\allowbreak w_1,\ldots,w_s\}$ and edges
$cu_i,u_iw_i$ for $1\le i\le s$. Thus $|V(T_s)|=2s+1$.
For $s\ge2$, its diameter equals four.
\end{definition}

\begin{figure}[!htbp]
\centering
\begin{tikzpicture}[x=1cm,y=1cm,font=\small,dot/.style={circle,fill=black,inner sep=2pt},core/.style={circle,fill=blue!65!black,inner sep=2.7pt},leaf/.style={circle,fill=black!65,inner sep=1.8pt},term/.style={circle,fill=teal!70!black,inner sep=2.8pt},num/.style={circle,draw,fill=white,inner sep=1.5pt,minimum size=5.5mm},numblue/.style={num,draw=blue!70!black,fill=blue!9},numred/.style={num,draw=red!65!black,fill=red!8},boxnode/.style={rectangle,rounded corners=2pt,draw,fill=white,inner sep=3pt},blue/.style={blue!65!black,semithick},light/.style={black!60},red/.style={red!65!black,semithick}]
\coordinate (center) at (0.000,0.000);
\coordinate (u0) at (0.000,0.950);
\coordinate (w0) at (0.000,1.800);
\coordinate (u1) at (-0.904,0.294);
\coordinate (w1) at (-1.712,0.556);
\coordinate (u2) at (-0.558,-0.769);
\coordinate (w2) at (-1.058,-1.456);
\coordinate (u3) at (0.558,-0.769);
\coordinate (w3) at (1.058,-1.456);
\coordinate (u4) at (0.904,0.294);
\coordinate (w4) at (1.712,0.556);
\draw (center)--(u0);
\draw (u0)--(w0);
\draw (center)--(u1);
\draw (u1)--(w1);
\draw (center)--(u2);
\draw (u2)--(w2);
\draw (center)--(u3);
\draw (u3)--(w3);
\draw (center)--(u4);
\draw (u4)--(w4);
\node[numblue] at (center) {$c$};
\node[num] at (u0) {$u_1$};
\node[num] at (w0) {$w_1$};
\node[num] at (u1) {$u_2$};
\node[num] at (w1) {$w_2$};
\node[num] at (u2) {$u_3$};
\node[num] at (w2) {$w_3$};
\node[num] at (u3) {$u_4$};
\node[num] at (w3) {$w_4$};
\node[num] at (u4) {$u_5$};
\node[num] at (w4) {$w_5$};
\end{tikzpicture}
\caption[The length-two spider $T_5$]{The length-two spider $T_5$ with center $c$, intermediate vertices $u_i$ and terminal vertices $w_i$. The general family has $s$ legs and $2s+1$ vertices.}
\label{fig:length-two-spider}
\end{figure}
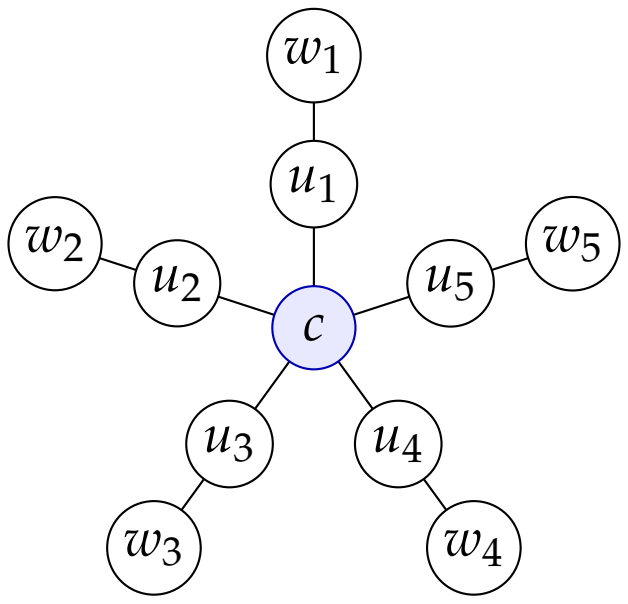

\begin{lemma}[Parity criterion]\label{tree:lem:criterion}
Fix $s\ge1$ and a positive integer $k$. Suppose there is an index $a\in\{0,2,\ldots,2s\}$ such that
\[
\gcd(k+a,k+j)=1\qquad\text{for every odd }j\in\{1,3,\ldots,2s-1\}.
\]
Then $T_s$ admits a $k$-prime labeling. Conversely, if $k$ is even, then this condition is necessary as well as sufficient.
\end{lemma}
\begin{proof}
Assign $k+a$ to the center. The two residual index blocks $0,\ldots,a-1$ and $a+1,\ldots,2s$ each have even length, so partition them into consecutive index pairs. Each pair has one even and one odd index, and its labels are coprime. Use the odd-index label as the vertex adjacent to the center and the even-index label as the terminal vertex. This yields a valid labeling.

If $k$ is even, the interval contains $s+1$ even numbers, which cannot be assigned to adjacent vertices. The unique independent set of size $s+1$ in $T_s$ consists of its center and all $s$ terminal vertices: if the center is absent, at most one vertex from each of the $s$ edges $u_iw_i$ may be chosen. Thus the center must receive an even label, and the intermediate vertices receive all $s$ odd labels. Necessity follows.
\end{proof}

\begin{lemma}[CRT obstruction]\label{tree:lem:crt}
Suppose for each even index $i\in\{0,2,\ldots,2s\}$ we can find an odd prime $p_i<2s+1$ and an odd index $j_i\in\{1,3,\ldots,2s-1\}$ such that $i\equiv j_i\pmod{p_i}$; moreover, whenever $p_i=p_h$ the indices $i,h$ share the same chosen residue modulo that prime. Then $T_s$ is not uniformly prime.
\end{lemma}
\begin{proof}
For each distinct chosen prime $p$, impose $k\equiv-i\pmod p$ for any index $i$ assigned that prime. Impose additionally $k\equiv0\pmod2$. The moduli are pairwise coprime, so CRT supplies an even positive solution $k$. Then each even label $k+i$ shares its prime $p_i$ with the odd label $k+j_i$. By Lemma~\ref{tree:lem:criterion}, no $k$-prime labeling exists.
\end{proof}

Prescribed-interval labelings of one-point unions of paths, including $Y$- and $X$-trees, were considered in~\cite{ArockiamaryVijayalakshmi2020Paths}. The broadly worded equal-leg assertion of Arockiamary and Vijayalakshmi~\cite[Theorem 2.1 and Remark 2.1]{ArockiamaryVijayalakshmi2025Paths} includes a prime-in-interval hypothesis and also discusses an even-start limitation in the power-of-two-leg case. An all-start interpretation of the assertion is false even on an interval containing primes: the obstruction in Proposition~\ref{prop:T10-explicit} occurs on $[2385184,2385204]$, which contains the primes $2385191$ and $2385199$ (both verified by trial division). In addition, the labeling formula in Case 1(i) gives adjacent labels 3 and 6 at $k=3,n=2,r=3$; this is a defect of that formula, not an obstruction to the graph itself. This distinction is essential for the uniform classification.

\subsection{Classification of equal-leg spiders}
\begin{theorem}[Computer-assisted classification]\label{tree:thm:classification}
For every integer $s\ge1$, the spider $T_s$ is uniformly prime
if and only if $1\le s\le9$. In particular, $T_s$ is not uniformly
prime for every $s\ge10$.
\end{theorem}
\begin{proof}
For $1\le s\le9$, the supplementary program
\texttt{verify\_spider\_positive.cpp} checks the sufficient parity criterion for every residue (both odd
and even starting labels) modulo the product of all primes below $2s+1$.
Periodicity of gcds then proves the positive cases. For $s=10$, the
explicit obstruction below applies. For $11\le s\le163$,
the finite CRT certificates are verified by exact arithmetic checks. A certificate consists of pairs
$(p,r)$ specifying $k\equiv-r\pmod p$; the verifier checks that
all even indices $0,2,\ldots,2s$ are congruent to some listed $r$
modulo $p$, and that each such residue is represented by an odd
index $1,3,\ldots,2s-1$. As sample complete certificates, the
following pairs suffice for $s=11$ and $s=12$:
\[
\begin{array}{c|l}
s & (p,r)\\ \hline
11&(3,1),(5,3),(7,6),(11,1),(13,1),(17,0),(19,2)\\
12&(3,0),(5,4),(7,1),(11,5),(13,10),(17,3),(19,2)
\end{array}
\]
For $13\le s\le163$, the file
\texttt{spider\_crt\_certificates\_13\_163.csv} contains one complete
certificate for each $s$. The independent program
\texttt{verify\_spider\_crt\_13\_163.py} verifies the distinctness
and primality of the moduli, the existence of an odd partner for every
chosen residue, and coverage of every even index. All 151 certificates
pass these exact tests. The certificates for $s=11,12$ are displayed above.
For $s\ge164$ we use a different, uniform prime-reservation construction.

Put $L=\lfloor\log_2 s\rfloor+1$. Suppose that the open intervals
\[
 I_1=(3s/4,s),\qquad I_2=(s,3s/2)
\]
each contain at least $L$ primes. Choose distinct primes
$q_0,\ldots,q_{L-1}\in I_1$ and
$Q_0,\ldots,Q_{L-1}\in I_2$. They are all odd for $s\ge164$.
Impose the following compatible congruences:
\[
\begin{aligned}
 k&\equiv0\pmod2,\\
 k&\equiv0\pmod p &&\text{for each odd prime }p\le s
       \text{ not among the }q_a,\\
 k&\equiv-2^{a+1}\pmod{q_a} &&(0\le a<L),\\
 k&\equiv-2q_a\pmod{Q_a} &&(0\le a<L).
\end{aligned}
\]
All prime moduli are distinct, so CRT gives an even positive $k$.
We verify the obstruction of Lemma~\ref{tree:lem:crt}. The even index $0$
has odd partner $3$, since $3$ is an unreserved prime. For an even
index $2i$ with $1\le i\le s$, if $i$ has an odd prime divisor
$p\notin\{q_a\}$, then $k+2i$ and $k+p$ are both divisible by $p$;
$p\in\{1,3,\ldots,2s-1\}$. Otherwise, since every
$q_a>3s/4$ and $i\le s$, either $i=2^a$ for some $0\le a<L$
or $i=q_a$ for some $a$. In the first case, $q_a$ divides
$k+2^{a+1}$ and an odd-index label with index
$2^{a+1}\pm q_a$ in $[1,2s-1]$: if $2^{a+1}>q_a$ take the
minus sign, and otherwise take the plus sign. In the second case,
$Q_a$ divides $k+2q_a$ and the odd-index label with index
$2q_a-Q_a$. This index is positive because
$2q_a>3s/2>Q_a$, and is less than $2s$.
Thus every even index is obstructed, and Lemma~\ref{tree:lem:crt} applies.

It remains to verify the required prime counts for all $s\ge164$.
For $164\le s<6000$, the supplementary exact integer sieve
\texttt{verify\_spider\_new\_threshold.py} checks
\[
 \pi(s-1)-\pi(\lfloor3s/4\rfloor)\ge L,\qquad
 \pi(\lceil3s/2\rceil-1)-\pi(s)\ge L.
\]
For $s\ge6000$, we use the Rosser--Schoenfeld inequalities~\cite{tree:RosserSchoenfeld1962}
\[
 \frac{x}{\log x}<\pi(x)<\frac{1.25506x}{\log x}
 \qquad(x\ge17).
\]
Writing $t=\log s$, $a=\log(4/3)$ and $b=\log(3/2)$ gives
\[
\begin{split}
 \pi(s-1)-\pi(3s/4)
 &>\frac{s}{t}\left(1-\frac{0.941295t}{t-a}\right)-1,\\
 \pi(\lceil3s/2\rceil-1)-\pi(s)
 &>\frac{s}{t}\left(\frac{1.5t}{t+b}-1.25506\right)-1.
\end{split}
\]
For clarity, set
\[
 F_1(t)=1-\frac{0.941295t}{t-a},\qquad
 F_2(t)=\frac{1.5t}{t+b}-1.25506.
\]
Their derivatives are
\[
 F_1'(t)=\frac{0.941295a}{(t-a)^2}>0,\qquad
 F_2'(t)=\frac{1.5b}{(t+b)^2}>0.
\]
At $t_0=\log6000$ both factors are positive. Thus for
$s\ge6000$ each is at least its positive value at $t_0$.
Also, $s/(\log s\,(\log_2s+2))$ is increasing for $s\ge6000$:
its logarithmic derivative is
\[
 \frac1s\left(1-\frac1{\log s}
 -\frac{1}{(\log2)(\log_2s+2)}\right)>0.
\]
At $s=6000$, the first lower bound is greater than $17.28$;
the second is greater than $121.86$. In particular,
\[
 17.28>\log_2(6000)+2>\log_2(6000)+1,
 \qquad 121.86>\log_2(6000)+2.
\]
Indeed, each $F_i(\log s)$ is positive and nondecreasing,
$s/(\log s(\log_2s+2))$ is increasing, and
$-1/(\log_2s+2)$ is increasing. Hence each displayed lower
bound, divided by $\log_2s+2$, is nondecreasing for $s\ge6000$.
At $s=6000$ the first lower bound exceeds $17.28$, whereas
$\log_2(6000)+2<14.56$; the second exceeds $121.86$.
Thus the normalized lower bounds exceed $1$ at $6000$ and
remain greater than $1$ thereafter. Both prime counts therefore
exceed $\log_2s+2> L$. The two intervals therefore contain enough
primes for every $s\ge164$, completing the negative classification.
\end{proof}

\begin{example}[An odd-starting interval that is labelable]
The interval $[771323,771343]$ admits a labeling of $T_{10}$.
Put $771323$ at the center and use the following ordered
intermediate--leaf pairs:
\[
\begin{array}{rrrr}
(771325,771338)&(771329,771330)&(771334,771333)&(771336,771331)\\
(771324,771337)&(771339,771328)&(771340,771327)&(771341,771326)\\
(771342,771335)&(771343,771332)&&
\end{array}
\]
Every displayed pair is coprime, and every first entry is
coprime to the center. In this interval, direct gcd checks show that none of the even
offsets $a=0,2,\ldots,20$ satisfies the sufficient condition in
Lemma~\ref{tree:lem:criterion}, despite the displayed valid labeling.
Thus the parity criterion is not necessary for odd starting values.
\end{example}

\begin{proposition}[An explicit certificate for the first excluded case]\label{prop:T10-explicit}
The spider $T_{10}$ is prime but is not uniformly prime. In particular,
the interval $[2385184,2385204]$ does not admit a $2385184$-prime labeling of $T_{10}$.
\end{proposition}
\begin{proof}
Put $k=2385184$. For each even index $i\in\{0,2,\ldots,20\}$,
the following table gives an odd index $j$ and a common divisor
of $k+i$ and $k+j$:
\[
\begin{array}{c|rrrrrrrrrrr}
i&0&2&4&6&8&10&12&14&16&18&20\\ \hline
j&19&5&17&1&5&3&1&5&1&1&5\\
d&19&3&13&5&3&7&11&3&5&17&3
\end{array}
\]
Each displayed $d>1$ divides both $k+i$ and $k+j$.
The necessity assertion of Lemma~\ref{tree:lem:criterion} therefore excludes
a $k$-prime labeling. Ordinary primality follows by labeling the center
with $1$ and assigning $2i,2i+1$ to the $i$th leg.
\end{proof}

\begin{corollary}
For every odd $n\ge21$, there exists a tree of order $n$ and diameter four that is not uniformly prime.
\end{corollary}
\begin{proof}
Write $n=2s+1$ with $s\ge10$ and take $T_s$.
Apply Theorem~\ref{tree:thm:classification}.
\end{proof}

The length-two-spider classification above concerns arbitrarily many legs of one fixed length. For spiders with exactly three legs of arbitrary positive lengths, Corollary~\ref{cor:tripod-upg} gives an unrestricted UPG theorem, using the branch-graft construction of Section~\ref{nav:sec:universal-graft}.

\section{Perfect binary trees and full-tree inflation}\label{nav:sec:binary-trees}\label{sec:perfect-binary}
\begin{definition}[Perfect binary tree]\label{def:perfect-binary}
Let $B_h$ denote the rooted perfect binary tree of height $h$, with every internal vertex having two children and all leaves at depth $h$. Its order is $2^{h+1}-1$.
\end{definition}

Ordinary prime labelings of perfect binary trees were established by Fu and Huang~\cite{FuHuang1994}; Chang~\cite{Chang2014} treated complete binary trees of arbitrary order. Carter and Fox~\cite{CarterFox2022} established odd prime labelings of perfect binary trees. Here we consider arbitrary consecutive intervals of integers.

\begin{theorem}\label{thm:perfect-binary}
Every perfect binary tree $B_h$, $h\ge0$, is uniformly prime. More precisely, for an interval starting at $a$, the root can receive $a+2^h-1$ if $a$ is even, and $a$ if $a$ is odd. In each case the labeling is a fixed offset template depending only on $h$ and the parity of $a$, and every edge difference is a power of two.
\end{theorem}
\begin{proof}
The assertion for $h=0$ is immediate. For even $a$ and $h\ge1$, enumerate the vertices in inorder, starting at index zero, and assign index $i$ the label $a+i$. Inorder indices of leaves are even and those of internal vertices are odd: this follows recursively from the inorder traversal, or from the alternating occurrence of leaves and internal vertices. At a vertex whose descendant subtree has height $t\ge1$, the indices of its children differ from its own by $2^{t-1}$ in absolute value, since each child subtree has $2^t-1$ vertices and its root is at the middle index. Thus edges incident with leaves have difference one, and all other edges join odd labels with power-of-two differences. All edges are coprime. The root has index $2^h-1$.

For odd $a$, proceed by induction on $h$, using the even-starting construction at every height. Assign $a$ to the root and partition the remaining labels into
\[
[a+1,a+2^h-1],\qquad [a+2^h,a+2^{h+1}-2].
\]
Both intervals have order $2^h-1$. The first starts at an even integer, so the left subtree root receives $a+2^{h-1}$. The second starts at an odd integer, so by induction the right subtree root receives $a+2^h$. All subtree edges are coprime and have power-of-two differences. The two new edges have differences $2^{h-1}$ and $2^h$, respectively, and their common root label $a$ is odd, so both are coprime. The intervals and the root label partition the required labels. Both constructions depend only on the parity of $a$ in offset coordinates, completing the induction.
\end{proof}

\begin{figure}[htbp]
\centering
\begin{tikzpicture}[every node/.style={circle,draw,inner sep=2pt,minimum size=6mm,font=\small},level distance=11mm]
\foreach \shift/\labRoot/\labL/\labR/\labLL/\labLR/\labRL/\labRR in {0/13/11/15/10/12/14/16,7/11/13/15/12/14/16/17}{
\begin{scope}[xshift=\shift cm]
\node (r) at (0,2) {\labRoot};
\node (l) at (-1.2,1) {\labL}; \node (s) at (1.2,1) {\labR};
\node (ll) at (-1.8,0) {\labLL}; \node (lr) at (-.6,0) {\labLR};
\node (rl) at (.6,0) {\labRL}; \node (rr) at (1.8,0) {\labRR};
\draw (r)--(l) (r)--(s) (l)--(ll) (l)--(lr) (s)--(rl) (s)--(rr);
\end{scope}}
\node[draw=none,rectangle] at (0,-.65) {Even start: $a=10$};
\node[draw=none,rectangle] at (7,-.65) {Odd start: $a=11$};
\end{tikzpicture}
\caption[Parity labelings of the perfect binary tree]{The two parity-dependent labelings of $B_2$ in Theorem~\ref{thm:perfect-binary}.}\label{fig:perfect-binary}
\end{figure}
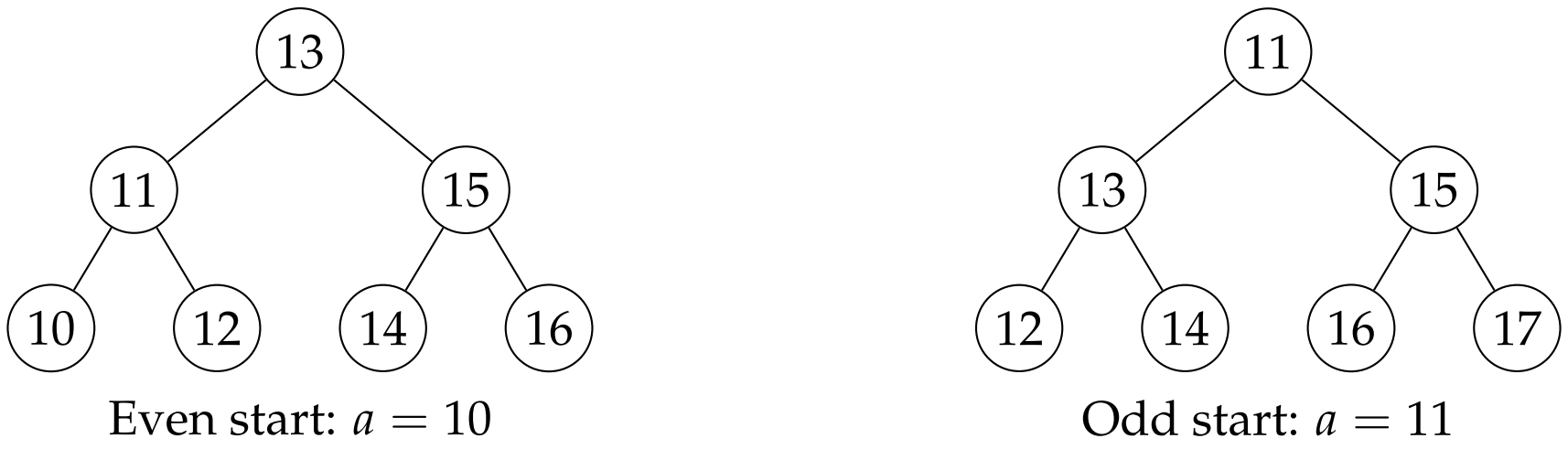

\begin{corollary}\label{cor:perfect-binary-template}
The template complexity of the perfect binary tree is
\[
\tau(B_h)=\begin{cases}1,&h=0,1,\\2,&h\ge2.\end{cases}
\]
\end{corollary}
\begin{proof}
Theorem~\ref{thm:perfect-binary} supplies two offset templates. For $h\ge2$ the tree has a vertex of degree three, so Proposition~\ref{uni:prop:template-one} excludes a single template. For $h=0,1$ the tree is a path (including the one-vertex path), and consecutive labels along it give one template.
\end{proof}

\begin{theorem}[Rooted binary trees with dyadic child orders]\label{thm:binary-dyadic-child}
Let $T$ be a rooted tree with at most two children at every vertex. Suppose that at each vertex having two children, at least one of the two child subtrees has order $2^h-1$ for some integer $h\ge1$. There is no restriction on the orders of subtrees at vertices with just one child. Then $T$ admits two parity templates, having the following additional boundary properties.
\begin{enumerate}
\item On every odd-start interval $[a,a+|V(T)|-1]$, the root receives $a$.
\item On every even-start interval of this order, the root receives $a+r$ for a fixed offset $r$ with $r+1$ a power of two. Consequently the root is coprime to the preceding odd label $a-1$.
\end{enumerate}
All edge differences in the two templates are powers of two.
\end{theorem}
\begin{proof}
We prove both assertions simultaneously by induction on the order. Denote the odd-start and even-start templates satisfying the boundary conditions by $O$ and $E$, respectively. Reversing the direction of an interval gives corresponding right-end boundary templates: reflect the offsets of $O$ in a block ending at an odd integer to place the root at that final integer; reflect the offsets of $E$ in a block ending at an even integer to connect its root to the following odd integer by a power-of-two difference. These reflection assertions follow directly because the reflected labels have the same numerical parities as their originals, and every edge difference is unchanged. A nonunit power-of-two difference in a coprime labeling has odd endpoints.

For a single vertex both templates label the root $a$. If the root has just one child, give the root $a$ and use the other starting-parity template on the remaining interval. When $a$ is even, its child uses $O$ and receives $a+1$. When $a$ is odd, its child uses $E$ on the block beginning at $a+1$, with the preceding-label property at $a$. Both new edges are coprime with power-of-two differences, and the boundary conditions for the entire tree hold with root offset zero.

Now let the root have two children $A,B$, naming their subtrees so that $P=|V(A)|=2^h-1$. Both subtrees satisfy the inductive hypotheses. On an odd start $a$, assign $a$ to the root, use $E$ on the $P$ labels $[a+1,a+P]$ for $A$, and then use $O$ on the remaining labels $[a+P+1,a+|V(T)|-1]$ for $B$. The first child edge is coprime by the preceding-odd-label property at $a$. The second child root is $a+P+1$; the difference $P+1=2^h$ is a power of two and both roots are odd. Thus both edges are coprime, and the root receives the first label as asserted.

On an even start $a$, put the labels of $A$ in $[a,a+P-1]$ using the reflected $E$ template (this block ends even). Put the root at $a+P$, which is odd, and use $E$ on the remaining block, starting at $a+P+1$, for $B$. Both new edges are coprime by the right-end and left-end versions of the boundary property. The root offset is $P$, with $P+1=2^h$, so the preceding-odd-label property also holds for the larger tree. In all cases the block assignments are bijections and all choices depend only on the starting parity and the fixed rooted tree, completing the induction.
\end{proof}

\begin{corollary}[All complete binary trees are uniformly prime]\label{cor:complete-binary-upg}
Every complete binary tree of every order $N\ge1$ is uniformly prime. Its template complexity is
\[
 \tau=\begin{cases}1,&1\le N\le4,\\2,&N\ge5.\end{cases}
\]
Here a complete binary tree has every level above the last filled, and its last level is filled from left to right; its order need not be one less than a power of two.
\end{corollary}
\begin{proof}
At each binary vertex of a complete tree, the last-level vertices in its descendant subtree are still filled from left to right. If the left child subtree does not have its full complement of deepest leaves, the right child subtree is perfect at the preceding height; if the right deepest level is nonempty, the left child subtree is perfect at the full height. Thus at least one child subtree is perfect whenever there are two children, including the case of a perfect descendant tree. Its order is one less than a power of two. Theorem~\ref{thm:binary-dyadic-child} applies, also when there is a vertex with only one child. Complete binary trees of orders one through four are paths; at order five and greater they contain a degree-three vertex, so a single template is impossible by Proposition~\ref{uni:prop:template-one}.
\end{proof}

This resolves the complete-binary-tree question for uniform prime labeling; Chang's theorem~\cite{Chang2014} concerned the ordinary initial interval. The rooted criterion is stronger than the complete-tree assertion: for example arbitrary unary chains are allowed, and a child of order one less than a power of two need not itself be perfect. The unrestricted full binary tree question is distinct and is not settled by this criterion.

\begin{theorem}[Joining binary trees with boundary templates]\label{thm:boundary-binary-join}
Let $A,B$ be two rooted binary trees satisfying the hypotheses of Theorem~\ref{thm:binary-dyadic-child}. Join their roots by a path of any positive length, using new vertices for its interior. The resulting subcubic tree admits a pair of parity templates; its complexity is two unless it is a path, in which case it is one.
\end{theorem}
\begin{proof}
Use a consecutive block for $A$, followed by the path-interior labels in increasing order, then a consecutive block for $B$. On each block choose the boundary template of Theorem~\ref{thm:binary-dyadic-child} appropriate to the parity of the boundary label facing the path. If that boundary label is odd, use $O$ (reflected on the left) so that the root is at the boundary and hence at difference one from the adjacent exterior label. If the boundary label is even, the adjacent exterior label is odd; use $E$ (reflected on the left) to make the joining edge coprime by the preceding- or following-odd-label property. This verifies both joins whenever the path has at least one interior vertex. If the connecting path consists of just one edge, the adjacent endpoints of the two blocks have opposite parities. On the odd side the root is that boundary label, and on the even side the $E$ boundary property supplies a coprime edge to it, as required. All remaining edges were verified in their blocks, and every path-interior edge is consecutive. The assignments are fixed offset templates for each starting parity. A connected nonpath tree has a degree-three vertex in this class, excluding complexity one.
\end{proof}

\subsection{Recursive path padding and a Fibonacci threshold}

For a rooted binary tree $T$ (each vertex has at most two children), let $h(T)$ be the least order of a rooted tree obtained by appending a possibly empty path below each original leaf, with no other additions, that satisfies the dyadic-child-order condition of Theorem~\ref{thm:binary-dyadic-child}. The original rooted tree is retained as an induced subtree. The following recurrence gives the exact optimum within this class of augmentations.

\begin{proposition}[Optimal recursive leaf-path padding]\label{prop:dyadic-padding-recurrence}
Write $P(x)$ for the least power of two at least the positive integer $x$, and set $u(T)=h(T)+1$. Then
\[
\begin{array}{ll}
u(T)=2,&T\text{ a singleton},\\
u(T)=u(A)+1,&\text{one child subtree }A,\\
u(T)=\min\{P(u(A))+u(B),\ u(A)+P(u(B))\},
 &\text{two child subtrees }A,B .
\end{array}
\]
Moreover there is an admissible leaf-path extension at every order at least $h(T)$, and all such constructions preserve the maximum-degree bound three.
\end{proposition}
\begin{proof}
Any rooted tree satisfying the dyadic-child-order condition has a leaf at which its order can be increased arbitrarily by appending a path while retaining that condition. Indeed, at each binary vertex designate one child subtree of dyadic-minus-one order as the fixed child, and follow the other child when constructing a path from the root to a leaf; at unary vertices follow the unique child. Appending at the resulting leaf changes none of the designated subtree orders, and creates only unary vertices and a leaf. Thus once an admissible extension is obtained at a given order, all larger orders are possible by extending a path at a descendant of an original leaf.

For a singleton the minimum is one; for a unary root the only restriction is that on its child subtree. For a binary root, the two child subtrees must each be admissible after padding, and at least one must have order one less than a power of two. Their minimum admissible orders are $h(A),h(B)$ by induction. The smallest eligible order of the first of them if it is designated as the fixed child is $P(h(A)+1)-1$, and otherwise it can use $h(A)$. The preceding flexible-leaf argument realizes either of these sizes and the corresponding choices for the second child independently. Including the root and adding one to the minimum order gives exactly the displayed recurrence. This also proves finiteness by induction. Appending paths to leaves introduces no vertex of degree greater than three and never adds an edge between original vertices.
\end{proof}

\begin{theorem}[Fibonacci law for the dyadic-child padding invariant]\label{thm:fibonacci-padding}
Let $F_0=0,F_1=1,F_{j+2}=F_{j+1}+F_j$. For each integer $k\ge0$,
\[
 \boxed{\displaystyle
 \min\{|V(T)|:h(T)\ge2^k\}=F_{k+3}-1,}
\]
where the minimum is over rooted binary trees. In particular, if
$H(n)=\max_{|V(T)|=n}h(T)$ in that class, and
$\varphi=(1+\sqrt5)/2$, then
\[
 H(n)=\Theta\left(n^{\log_\varphi 2}\right).
\]
More explicitly, with $F_{k+3}\le n+1<F_{k+4}$ one has $2^k\le H(n)\le2^{k+1}-1$.
\end{theorem}
\begin{proof}
Put $A_k=F_{k+3}$ for $k\ge-2$, so $A_{-2}=A_{-1}=1$ and $A_0=2$. We first prove a lower bound on the original order necessary to produce a large value of $u$ in Proposition~\ref{prop:dyadic-padding-recurrence}. Define a continuous, increasing, piecewise-linear function $W$ on $[2,\infty)$ by $W(2)=2$, $W(3)=3$ and linearity between them. For each $k\ge1$ specify its values at the three points
\[
 (2^k+1,A_k),\qquad
 (3\cdot2^{k-1}+1,2A_{k-1}),\qquad
 (2^{k+1}+1,A_{k+1}),
\]
and interpolate on each of the two adjacent intervals. These specifications agree at shared endpoints. The two slopes on the $k$th interval, respectively, are
\[
 a_k=\frac{A_{k-3}}{2^{k-1}},\qquad
 b_k=\frac{A_{k-2}}{2^{k-1}}.
\]
We have $0<a_k\le b_k\le1$, and both slope sequences are nonincreasing, since consecutive $A_i$ grow by at most a factor two. In particular $W(x+1)\le W(x)+1$.

We claim, for integers $x\ge y\ge2$, that
\[
 W(\min\{P(x)+y,x+P(y)\})\le W(x)+W(y).
\]
Choose $k,j\ge0$ so that $2^k+1\le x\le2^{k+1}$ and $2^j+1\le y\le2^{j+1}$. Then $j\le k$, $P(x)=2^{k+1}$ and $P(y)=2^{j+1}$. The case $k=j=0$ is $x=y=2$, giving $W(4)=4$. For the other cases:
\begin{itemize}
\item If $j\le k-2$, use the upper argument $x+P(y)$. All slopes at or beyond $x$ are at most $b_k$. The increment in $W$ is at most
\[
 b_k2^{j+1}=A_{k-2}2^{j-k+2}\le A_j\le W(y),
\]
using at most factor-two growth of $A_i$.
\item If $j=k-1$, write $x=2^k+1+t$, so $0\le t<2^k$. Again use $x+P(y)=2^{k+1}+1+t$, in the first half of the next interval of $W$. Its value is $A_{k+1}+a_{k+1}t$. Meanwhile $W(x)\ge A_k+a_kt$ and $W(y)\ge A_{k-1}$. The recurrence of the $A_i$ and $a_{k+1}\le a_k$ prove the claim.
\item If $j=k\ge1$, write $y=2^k+1+t$. Use the upper argument $P(x)+y=3\cdot2^k+1+t$, in the second half of the next interval, whose value is $2A_k+b_{k+1}t$. Since $x\ge y$, the sum of the two original weights is at least $2A_k+2a_kt$. The required slope inequality $b_{k+1}\le2a_k$ follows from $A_{k-1}\le4A_{k-3}$.
\end{itemize}
Together these prove the claim. Using it at binary vertices, the unit-increment inequality at unary vertices, and $W(2)=2$ at leaves, induction on the recurrence gives
\[
 W(u(T))\le |V(T)|+1.
\]
The original order-plus-one is additive at a binary vertex and increases by one at a unary vertex, exactly as required for this induction. If $h(T)\ge2^k$, then $u(T)\ge2^k+1$ and monotonicity gives $W(u(T))\ge A_k$ (including $k=0$). Thus $|V(T)|\ge A_k-1$.

For equality construct $T_0$ as a singleton, $T_1$ as a unary vertex over a singleton, and for $k\ge2$ let the root of $T_k$ have child subtrees $T_{k-1}$ and $T_{k-2}$. Their orders obey $|V(T_k)|+1=(|V(T_{k-1})|+1)+(|V(T_{k-2})|+1)$, hence are $A_k-1$. By the padding recurrence their $u$ values are exactly $2^k+1$: if the child values are $2^{k-1}+1$ and $2^{k-2}+1$, their rounded powers are $2^k$ and $2^{k-1}$, and the smaller of the two possible sums is $2^k+1$. The initial values are two and three. This proves exact equality in the threshold.

For the stated bounds on $H(n)$, the lower bound follows by adding unary vertices above the root of $T_k$ to achieve order $n$ (the recurrence never decreases). The upper bound follows from the threshold for $k+1$. The classical Fibonacci growth $F_j=\Theta(\varphi^j)$ now proves the growth law. In particular the exponent is sharp for this restricted rooted padding method, not a lower bound on general parity-template augmentation.
\end{proof}

\begin{corollary}[Polynomial degree-preserving parity extensions of all subcubic trees]\label{cor:subcubic-parity-extension}
Every subcubic tree of order $n$ has a subcubic induced tree extension of order $O(n^{\log_\varphi2})$ admitting two parity templates. Such extensions exist at every sufficiently large order, with a sufficient threshold $O(n^{\log_\varphi2})$. In the notation of the dyadic-span theory, this also gives $s_2(T)=O(n^{\log_\varphi2})$ and $\mu_{\rm par}(T)=O(n^{\log_\varphi2})$.
\end{corollary}
\begin{proof}
Root a nontrivial tree at any leaf (a singleton has no children). Apply Proposition~\ref{prop:dyadic-padding-recurrence} and Theorem~\ref{thm:fibonacci-padding} to obtain the padding of order $h(T)=O(n^{\log_\varphi2})$. It preserves degree at most three and admits the parity templates of Theorem~\ref{thm:binary-dyadic-child}. The flexible-leaf argument permits every larger order. Restrict either template to the original vertices to obtain a dyadic injection of span at most the host order; the same host is an admissible parity-template induced extension for $\mu_{\rm par}$. The improvement here is the two-template and degree-preserving conclusions together, not the unrestricted linear host-order bound of Corollary~\ref{cor:degree-preserving-extension}.
\end{proof}

\subsection{Weighted leaf inflation of full binary trees}

A full binary tree is a rooted tree in which every vertex has zero or two children. We call a pair of parity templates a strict boundary pair when it has these properties: on even starts all internal vertices have odd labels and all leaves even labels, and the root offset $r$ has $r+1$ a power of two; on odd starts the root is at the first label, every internal vertex is odd, and the unique odd-labeled leaf is at the last label. A singleton satisfies both conventions.

\begin{lemma}[Strict pairs for the dyadic-child class]\label{lem:strict-full-binary}
Every full binary tree satisfying the hypotheses of Theorem~\ref{thm:binary-dyadic-child} has a strict boundary pair.
\end{lemma}
\begin{proof}
Follow the simultaneous induction of that theorem. At a binary root, the even-start construction places the root at an odd label after the odd-order designated child block; the other block also starts even and the reflected even-start block preserves numerical parity. By induction every internal vertex is odd and every leaf even. The root has the required dyadic access. For an odd start, the root is first and odd, the first child block starts even and has all leaves even, and the second starts odd and has exactly its final leaf odd. That leaf is last in the entire interval. The singleton is immediate.
\end{proof}

\begin{theorem}[Weighted leaf inflation]\label{thm:weighted-full-binary-inflation}
Let $S$ be a nonsingleton full binary tree with a strict boundary pair. At each leaf $v$ graft a rooted full binary tree $A_v$, identifying its root with $v$, where $A_v$ has a strict boundary pair and odd order $L_v$. Consider each of the two templates of $S$ as an ordering of its vertices by offset. In this ordering replace each leaf position by a consecutive block of length $L_v$, and keep one position for each internal vertex. Let $E(v)$ and $O(v)$ denote the first offsets of the resulting positions or blocks on the even-start and odd-start sides, respectively. If $r$ is the root of $S$ and $w$ is its odd-labeled leaf in the odd-start template, the following conditions suffice for the inflated tree to have a strict boundary pair:
\begin{enumerate}
\item $E(r)+1$ is a power of two;
\item for each edge $uv$ between two internal vertices of $S$, both $|E(u)-E(v)|$ and $|O(u)-O(v)|$ are powers of two;
\item for the parent $z$ of $w$, $|O(z)-O(w)|$ is a power of two.
\end{enumerate}
In particular all these conditions automatically hold if every $L_v$ equals the same $L=2^h-1$ with $h\ge1$, even when the replacement trees are not isomorphic.
\end{theorem}
\begin{proof}
All leaf-block orders are odd, so the expansion preserves the numerical parity of every original internal position and of the first and last labels of each leaf block. On the even-start side all internal vertices receive odd labels, and all leaf blocks start and end even. Every original leaf edge had difference one in a parity template because its leaf was even. The original parent singleton is therefore consecutive to the nearest boundary of the new leaf block. Use the even-start strict template of $A_v$, reflected if necessary, to join its root coprimely to this exterior odd parent label by its preceding- or following-label dyadic-access property. Internal edges of the new blocks are already verified. The conditions on the original internal edges give powers of two between odd labels, and the even-start root access condition holds by the first condition. All inflated internal vertices are odd and all inflated leaves even.

On the odd-start side the original internal vertices are odd and the odd leaf $w$ occupies the last position. Every other leaf is even and is treated by its adjacent even-start block as above. The last, special leaf block begins odd, so use its odd-start template with its root at the first label of that block; its edge to the original parent is coprime by the third condition. This replacement has its sole odd leaf at the final label, all other blocks have even leaves, and the original internal root remains the first label. The other original internal edges are verified by the second condition. These give the required strict boundary pair with fixed offset assignments.

For the final assertion write $|S|=2m+1$. In the original even-start ordering the leaves have offsets $2j$, $0\le j\le m$, and the internal vertices have offsets $2j+1$, $0\le j<m$. An internal offset $2j+1$ becomes $(L+1)(j+1)-1$, so the differences between internal vertices and the quantity $E(r)+1$ are multiplied by $(L+1)/2$. In the odd-start ordering the internal vertices have offsets $2j$, $0\le j<m$, and the special last leaf has offset $2m$. Their new positions (first position for the leaf) are $(L+1)j$, so all required odd-start differences are also multiplied by $(L+1)/2$. Since $L+1$ is a power of two, this factor is a power of two and all conditions follow.
\end{proof}

\begin{corollary}[Heterogeneous inflation beyond the dyadic-child condition]\label{cor:heterogeneous-binary-inflation}
For every $t\ge0$ there is a full binary tree with a strict boundary pair of order $20\cdot2^t-1$ whose two root child subtrees have orders $14\cdot2^t-1$ and $6\cdot2^t-1$. In particular neither child has dyadic-minus-one order, yet the tree has template complexity two.
\end{corollary}
\begin{proof}
Use an eleven-vertex seed $S$ on $0,\ldots,10$ with root zero and edges
\[
 01,12,13,34,35,06,67,68,89,8\,10 .
\]
Here the last edge joins vertices eight and ten; the children of the root have order five each. Its even-start and odd-start strict vectors in vertex order are respectively
\[
 (3,7,6,9,8,10,5,4,1,0,2),\qquad
 (0,8,9,6,5,7,4,3,2,1,10).
\]
Directly, all nonunit differences join odd numerical labels and are powers of two, the internal offsets have the required parities, the even-start root offset is three, and vertex ten is the sole odd leaf of the second vector at its final label.

Replace the leaves in the vertex order $(2,4,5,7,9,10)$ by perfect full binary trees with orders one less than the respective weights
\[
 (2,4,8,2,2,2).
\]
The enlarged tree has order nineteen. The even-start internal offsets $E$ in the order $(0,1,3,6,8)$ are $(3,7,11,5,1)$; the odd-start internal offsets $O$ are $(0,16,8,4,2)$ and the special last leaf block begins at $18$. These are obtained by summing the replacement block orders in each original offset order. Every required difference in Theorem~\ref{thm:weighted-full-binary-inflation} is a power of two and $E(0)+1=4$. Multiplying every weight by $2^t$ multiplies $E(v)+1$ (for internal vertices) and $O(v)$ (for internal vertices and the special leaf) by $2^t$, retaining all power-of-two conditions. The replacement trees with these new orders are again perfect and have strict pairs by Lemma~\ref{lem:strict-full-binary}. The root children have the asserted orders, from the sums of the weights of their leaves minus one, and the total order is their sum plus one. Neither root child order plus one is a power of two. Thus the tree lies outside the dyadic-child criterion but admits two parity templates; it is not a path, so one does not suffice.
\end{proof}

\begin{remark}[Independent finite certificate through order thirty-five]\label{thm:full-binary-thirtyfive}
The stronger order-forty-one result in Theorem~\ref{thm:full-binary-fortyone} includes the order-thirty-five range. An independently prepared certificate for the $100,409$ rooted unordered full binary types through order $35$ is retained in \texttt{full\_binary35\_certificates.jsonl.gz} and \texttt{verify\_full\_binary35.py}; the verifier checks exhaustive canonical rooted types and both parity offset permutations. The later order-forty-one proof explains the same exhaustive generation and parity verification principle.
\end{remark}

\begin{proposition}[Boundary access is stronger than having two parity templates]\label{prop:full-boundary-gap}
There is a rooted full binary tree of order twenty-nine that admits two parity templates but does not admit an even-start parity template with root offset $r$ satisfying $r+1$ a power of two, nor an odd-start parity template with root at the first label.
\end{proposition}
\begin{proof}
Take the tree on $0,\ldots,28$ rooted at zero, with parent list for vertices $1,\ldots,28$ in order
\[
 (0,1,1,3,3,0,6,7,8,8,7,11,11,6,14,15,16,16,
 15,19,19,14,22,23,23,22,26,26).
\]
Its two unrestricted parity vectors are
\[
\begin{split}
 &(8,9,10,25,23,24,7,3,1,0,2,5,4,6,11,15,13,12,14,17,16,18,
 19,21,20,22,27,26,28),\\
 &(19,18,17,2,1,3,20,4,0,8,16,6,5,7,28,12,10,9,11,14,13,15,
 24,22,21,23,26,25,27).
\end{split}
\]
Their edge differences and parities are checked directly by the standalone verifier \texttt{verify\_boundary\_counterexample.cpp}.

For the negative part, the same program constructs the host on the twenty-nine offsets for each parity, joining two distinct offsets if their difference is one or if it is a power of two and both receive odd labels. By Lemma~\ref{lem:parity-difference} this is exactly the set of possible edges for a parity template. For the even-start test restrict the root domain to offsets $r$ with $r+1$ a power of two; for odd-start restrict it to zero. Every other initial domain consists of all host positions of degree at least the corresponding tree degree. At each recursive node remove such domain values that coincide with a different singleton domain, or have no possible neighbor in the domain of an adjacent tree vertex. Reject if any domain is empty, two singleton domains coincide, or the union of all domains has cardinality less than twenty-nine. These deletions and rejections are necessary for any bijective embedding. If all domains are singletons they verify a solution; otherwise choose a nonsingleton domain and branch on every value it contains. Recursing therefore exhausts all possible bijections, since each branch fixes a new vertex and only necessary conditions are used for pruning. There is no search cutoff or symmetry condition. The two root-restricted searches terminate with no solution (respectively $97,156$ and $93,542$ recursive calls). The unrestricted vectors and the exact negative tests establish the claim.
\end{proof}

The finite certificates and the weighted inflation construction give a larger class of two-template trees. The boundary counterexample shows that an induction requiring the strict root-boundary states at every arbitrary full binary subtree cannot by itself settle all such trees.

\section{Full binary trees: internal-core reduction and two-branch cases}\label{nav:sec:full-binary-core}

We now separate the ordering of the internal vertices from the assignment of leaves. This gives an exact finite criterion for arbitrary full binary trees, without prescribing the original root position in either parity template.

\begin{lemma}[Matching even leaves to neighboring odd positions]\label{lem:full-core-hall}
Let $v_0,\ldots,v_{r-1}$ occupy consecutive odd-label positions in an interval. Number the possible intervening even positions by $j=1,\ldots,r-1$, where position $j$ is between $v_{j-1}$ and $v_j$. Depending on the interval parity, allow also the two exterior slots $0,r$ (one immediately before and one immediately after the odd positions). At most one interior slot $s$ may be reserved and hence unavailable. Let $d_i$ be the nonnegative number of even-labeled leaves to be attached to $v_i$, and suppose their total equals the number of available even slots. They can be matched to neighboring even slots (a leaf of $v_i$ using slot $i$ or $i+1$) if and only if for every consecutive interval $i,\ldots,j$ of odd positions,
\[
 \sum_{t=i}^j d_t\le
 \#\bigl(\{i,i+1,\ldots,j+1\}\cap\{\text{available even slots}\}\bigr).
\]
\end{lemma}
\begin{proof}
Use a bipartite matching graph with $d_i$ distinct demand vertices for position $i$ and its available neighboring even slots. The inequality is necessary by Hall's theorem. For sufficiency, the set of odd positions represented in any subset of demand vertices decomposes into maximal consecutive runs. The possible slot neighborhoods of distinct runs are disjoint: if one run ends at $j$ and the next starts at $k\ge j+2$, their respective neighborhoods end at most at $j+1$ and start at least at $k$. Apply the given inequality to each run. Even a partial subset of the demands of a position has the same neighborhood and no larger size than the full demand. Summing the inequalities gives Hall's condition for every subset. Equal total sizes ensure every available even slot is used.
\end{proof}

\begin{theorem}[Exact full-binary parity-template reduction]\label{thm:full-core-reduction}
Let $T$ be a nonsingleton full binary tree of order $2m+1$, rooted at $r_0$, with $m$ internal vertices. A parity template on a prescribed starting parity is equivalent to the following finite ordering problem on about half its vertices.

Choose whether $r_0$ will be odd or even, and choose the odd-labeled leaves as follows:
\begin{center}
\begin{tabular}{c cc}
\toprule
Starting parity & Root odd & Root even\\
\midrule
even & no odd leaves & one odd leaf\\
odd & one odd leaf & two odd leaves\\
\bottomrule
\end{tabular}
\end{center}
All nonroot internal vertices must be odd. If the root is even, both its children must be among the chosen odd vertices. Form a tree $J$ on the odd vertices by taking their original edges and, in the root-even case, deleting the root and joining its two children by a distinguished edge. Put $r=|V(J)|$. Seek an ordering of $J$ on $0,\ldots,r-1$ in which every edge has a power-of-two difference, and the distinguished edge, when present, has difference one. In the latter case reserve even slot $s$ between its children. Other even vertices are leaves; let $d_i$ count their demand at the vertex of odd index $i$.

Write $S_k=\sum_{0\le i<k}(d_i-1)$, with $S_0=0$. The remaining criterion is exactly the following:
\[
\begin{array}{c|c|l}
 \text{Start}&\text{Root}&\text{Allowed partial sums}\\\midrule
 \text{even}&\text{odd}&0\le S_k\le1,\quad S_r=1\\
 \text{odd}&\text{odd}&-1\le S_k\le0,\quad S_r=-1\\
 \text{even}&\text{even}&
 0\le S_k\le1\ (k<s),\ S_s=0,\ -1\le S_k\le0\ (k>s),\ S_r=0\\
 \text{odd}&\text{even}&
 -1\le S_k\le0\ (k<s),\ S_s=-1,\ -2\le S_k\le-1\ (k>s),\ S_r=-2 .
\end{array}
\]
\end{theorem}
\begin{proof}
In a parity template an even label has only unit-difference incident edges (Lemma~\ref{lem:parity-difference}). Every nonroot internal vertex has degree three and hence is odd. The root has degree two; comparing the number of odd slots with $m$ or $m-1$ gives exactly the four choices of odd leaves in the table. If the root is even, its two children are necessarily odd and must occupy the two consecutive odd positions on either side of its even label. The odd-vertex induced subgraph is connected when the root is odd; when the root is even, adding the distinguished edge connects its two parts to give a tree. This also covers the case where a root child is a chosen odd leaf. Every original edge between odd vertices has even power-of-two difference, which becomes a power-of-two difference after dividing the odd-position spacing by two. The new distinguished edge has difference one in those indices. Every remaining even leaf must use a slot adjacent to its parent. Thus Lemma~\ref{lem:full-core-hall} gives precisely the remaining obstruction.

To evaluate its inequalities, even starts have $r+1$ even slots before reservation, including both exteriors; odd starts have $r-1$ before reservation, with neither exterior. When no slot is reserved, the total $S_r$ is respectively one or minus one. The Hall inequality for any prefix and suffix gives respectively $0\le S_k\le1$ or $-1\le S_k\le0$. Conversely those bounds imply every interior interval inequality by taking differences of partial sums (the range has width one), and the prefixes and suffixes have the proper exterior-slot counts.

With a reserved slot $s$, in the even-start case a prefix of $k$ odd vertices has $k+1-\mathbf1_{s\le k}$ available slots, and the complementary suffix has $r-k+1-\mathbf1_{s\ge k}$. Their total demand in excess of $r$ is zero. The two inequalities therefore impose
\[
 -1+\mathbf1_{s\ge k}\le S_k\le1-\mathbf1_{s\le k}.
\]
These are the stated ranges. In the odd-start case, for a proper nonempty prefix and suffix their respective slot counts are $k-\mathbf1_{s\le k}$ and $r-k-\mathbf1_{s\ge k}$, and the total excess is minus two. Thus
\[
 -2+\mathbf1_{s\ge k}\le S_k\le-\mathbf1_{s\le k},
\]
giving the last row (the empty and full prefixes have their stated totals directly). Conversely any interior interval not using slot $s$ has its two partial sums in the same width-one range and satisfies the Hall inequality. If its neighborhood contains slot $s$, its later partial sum is no greater than the earlier one, by the change of ranges at the cut, giving the required stronger inequality with one slot removed. The prefix, suffix and full-interval counts are already verified. This proves the equivalence with all Hall inequalities in both reserved cases.

For sufficiency of the ordering formulation, put the odd labels in the order obtained, the even root (if present) at the reserved slot, and the other even leaves by Lemma~\ref{lem:full-core-hall}. Original odd--odd edge differences are twice powers of two and hence powers of two; the reserved root edges and the leaf edges have difference one. All labels are exhausted bijectively, and the same offsets work on every start of the specified parity. The singleton separately has a universal template.
\end{proof}

In particular, when the root is required to be odd, the nonzero demands $d_i-1$ must alternate in sign: beginning and ending with $+1$ for even starts, and beginning and ending with $-1$ for odd starts. This is a linear constraint on the order of the smaller core, in addition to the arithmetic edge constraints.

\begin{corollary}[Single-exponential recognition in the half-order model]\label{cor:full-core-recognition}
A full binary tree of order $N$ can be tested for the existence of a parity template on either specified parity in time $O(2^N\operatorname{poly}(N))$. The test also constructs a template when one exists.
\end{corollary}
\begin{proof}
The choices of root parity and the zero, one or two odd leaves in Theorem~\ref{thm:full-core-reduction} give polynomially many cases. If the root is even, enumerate also the reserved cut $s$ and the orientation of its two children in the two adjacent odd positions. For fixed such data, enumerate the possible words $(d_i-1)_{0\le i<r}$ permitted by the partial-sum table. There are at most $2^r$ such words: prescribe the subset of positions where the word is nonzero; in each width-one partial-sum segment the signs of nonzero terms must alternate and are determined by the initial partial sum. The cut and its prescribed value specify the initial state of the second segment when present. Words not ending at the prescribed sum are discarded.

For each word, label each host position with its required demand and restrict the domain of each vertex of $J$ to the positions of that demand. Add the fixed domains for the two distinguished-edge endpoints if present. Count bijective embeddings into the dyadic graph on $r$ positions by inclusion--exclusion over its subsets: the number of vertex maps respecting the edge and domain conditions and using every position is
\[
 \sum_{U\subseteq\{0,\ldots,r-1\}}(-1)^{r-|U|}
      \operatorname{hom}(J,D_r[U]),
\]
where $D_r[U]$ denotes the dyadic graph restricted to $U$, and the homomorphisms obey the stated vertex domains. Each summand is computable by the usual bottom-up tree recursion: for a root image, multiply the sums of counts over adjacent permissible child images. This uses polynomially many arithmetic operations per $U$; the counts have polynomial bit lengths since there are at most $r^r$ maps. There are $r$ vertices and $r$ positions, so using every position is equivalent to being bijective. A positive count gives a witness by successively fixing one domain and recomputing the count, and then the even leaves are obtained by matching. There are at most $2^r$ words and $2^r$ subsets for each, and $r\le(N+1)/2$. The stated time bound follows, including the polynomial overhead for the choices and witness extraction.
\end{proof}

\begin{corollary}[An even-to-odd conversion]\label{cor:full-core-insert}
Suppose a full binary tree has an even-start parity template with every internal vertex odd, and let $v_0,\ldots,v_{m-1}$ be its internal-vertex ordering in odd indices, with demands $d_i$. If $i$ is at or before the first position having $d_i=2$, and $m-i$ is a power of two, then it also has an odd-start parity template with every internal vertex odd. In particular this conversion always applies if $m$ is a power of two.
\end{corollary}
\begin{proof}
The even-start partial sums belong to $\{0,1\}$, so every position before the first positive entry has $d_i=1$ and the first positive entry has $d_i=2$. Thus the vertex $v_i$ has a leaf. Make one such leaf the new odd vertex at position $m$, decrement the demand of $v_i$ by one, and give the new vertex demand zero. All previous odd--odd edges remain dyadic in their indices, and the new edge is dyadic by the hypothesis $m-i$. Before the decrement the partial sums in the first part of the ordering are zero; after it the old partial sums have been reduced by one and belong to $\{-1,0\}$. After the final added vertex the sum is minus one. The odd-start root-odd case of Theorem~\ref{thm:full-core-reduction} supplies the labeling. If $m$ is a power of two, take $i=0$.
\end{proof}

\subsection{The full binary spider-core theorem}

The internal core of a nonsingleton full binary tree is the induced tree on its internal vertices. The following class has no restriction on the lengths of the chains in that core, or on the location of its root.

\begin{theorem}[All full binary trees with path or spider core admit two parity templates]\label{thm:full-spider-core}
Let $T$ be a full binary tree whose internal core has at most one vertex of degree three. Then $T$ admits a pair of parity templates, in each of which all internal vertices (including the original root) are odd. In particular $\tau(T)=2$ unless $T$ is a path.
\end{theorem}
\begin{proof}
The singleton is immediate. For a one-vertex internal core the tree is the three-vertex path: for an even start give the internal root offset one and the leaves offsets zero and two; for an odd start give the root offset zero and the leaves offsets one and two. Hereafter let $H$ be the rooted internal core, of at least two vertices. Put $d(v)$ equal to the number of its missing children relative to two, that is, the number of original leaf children, and give $v$ charge $d(v)-1$. For a nonroot vertex this charge is $2-\deg_H(v)$; for the root it is $1-\deg_H(v)$. By Theorem~\ref{thm:full-core-reduction}, it suffices for an even start to order $H$ dyadically with nonzero charges $+1,-1,+1,\ldots,+1$. For an odd start, choose one original leaf to add as an odd vertex, lower its parent's charge by one, and give the new vertex charge $-1$. It then suffices to order this enlarged core dyadically with nonzero charges $-1,+1,-1,\ldots,-1$.

We use two elementary path-ordering facts. First, an interval of length $q$ can be traversed by a path with differences one or two starting at any specified position and ending at either chosen boundary distinct from the start (except the trivial singleton). This is Lemma~\ref{lem:flexible-endpoint} with reflection and reversal. Second, two arms of lengths $s\le t$ from a common center can be placed on the consecutive positive indices $1,\ldots,s+t$ with their center at zero, using the smaller arm consecutively on $1,\ldots,s$ and the larger arm on the remaining block. The latter starts at the first power of two exceeding $s$, which lies in $[s+1,s+t]$, and uses the preceding path fact to exhaust the block. Thus both arms have dyadic differences, including their joins.

If $H$ is a path rooted at an endpoint, the only nonzero charge is $+1$ at the other endpoint. Its ordinary consecutive ordering works for even starts. Add the odd leaf at that other endpoint for odd starts: its old charge becomes zero and the added leaf has charge $-1$. The enlarged path in consecutive order works again. If $H$ is a path rooted at an interior vertex, the charges along its path are $+1,-1,+1$. This gives the even ordering. For odd starts extend its longer root arm by an odd leaf at the far endpoint. The root and the new leaf are negative and the other endpoint positive. Place the root at zero, the shorter unextended arm first and the extended one later using the two-arm fact. Their nonzero charges are then $-1,+1,-1$.

Now let $H$ be a three-arm spider. Its degree-three center is not the root, which has at most two children in $H$. Call its root-containing arm $A$, of length $a$, and the others $B,C$, of lengths $b,c$. The center has charge $-1$. If the root is the endpoint of $A$, it has charge zero and the other two endpoints are positive. For even starts put the $B$ arm on consecutive negative indices from center zero (its positive endpoint precedes the center), and put $A,C$ on positive indices by the two-arm fact in increasing order of their lengths. There is just one positive endpoint after the center. For odd starts extend the longer of $B,C$ with the special odd leaf, making its former endpoint zero and the new endpoint negative. Put $A$ on negative indices and use the two-arm fact with the unextended and extended arms on positive indices, in that order. The nonzero charges are then $-1,+1,-1$.

It remains to treat the root strictly inside $A$, so $a\ge2$. In this case the root is negative and all three arm endpoints are positive. For odd starts, extend the longer of $B,C$ by the special odd leaf. Use the reflected two-arm construction on the negative indices, with the shorter unextended arm closer to zero and the extended arm farther away. The nonzero charges before the center are therefore $-1,+1$. Put $A$ on indices $1,\ldots,a$ by a dyadic path starting at two and ending at one, possible by the path fact. Its positive endpoint is at one and its interior negative root at a larger index. Thus the complete charge sequence is $-1,+1,-1,+1,-1$, as required.

For even starts in this interior-root case, put $B$ on consecutive negative indices. It gives the first positive charge; the center gives the first negative charge. On the remaining positive indices $[1,a+c]$ we need the two arms $A,C$ ordered so that their three nonzero charges are $+1,-1,+1$, with the root inside $A$ as the negative. We give a construction for every $a,c$:
\begin{itemize}
\item If a power of two is in $[c+1,c+a-1]$, use $C$ consecutively on $[1,c]$ and start $A$ at that power in $[c+1,c+a]$, ending its path at $c+a$ by the path fact. The $C$ endpoint precedes the root in the $A$ block, and the $A$ endpoint follows it.
\item If no such power exists, then $c\ge a$ (otherwise the first power exceeding $c$ is at most $2c\le c+a-1$). If $a$ itself is a power of two, place $A$ decreasingly on $[1,a]$, starting at $a$. Use the $C$ block $[a+1,a+c]$ starting at $2a$, possible since $c\ge a$. The $A$ endpoint is now first, then its interior root, then the $C$ endpoint.
\item If $a+1$ is a power of two, place $A$ decreasingly on $[2,a+1]$ beginning at $a+1$. Give $C$ the path $1,a+2,a+3,\ldots,a+c$, whose only nonunit jump is $a+1$. Its endpoint follows the entire $A$ block and again the signs are correct.
\item In the remaining case put $x$ equal to the least power of two at least $a+2$. We have $a\ge3$ and $c\ge x$: otherwise $x>c$ and the absence of powers in $[c+1,c+a-1]$ would imply $x\ge c+a\ge2a$, while $x\le2a+2$. The only possible powers in that range would make $a$ or $a+1$ a power of two, already treated. Give $A$ the block $[x-1,x+a-2]$ starting at $x$ and ending at $x+a-2$ by the path fact (the starting position is not the last). The remaining indices for $C$ are the prefix $[1,x-2]$ and suffix $[x+a-1,c+a]$. The suffix has length at least two. Traverse the prefix increasingly from one, replacing its edge $a-1,a$ by a detour through the suffix: jump to $x+a-1$, traverse a dyadic path through all the suffix labels ending at $x+a$ (list even offsets increasingly then odd offsets decreasingly, relative to the suffix start), and jump back to $a$. Both joins have difference $x$. The prefix contains $a-1,a$ because $x\ge a+2$. The $C$ path ends at $x-2$, before the $A$ block. The root inside $A$ precedes its final endpoint. Thus all three required signs occur in order, even though the labels of $C$ lie on both sides of the $A$ block.
\end{itemize}
All edges from the center to the arms are unit or dyadic jumps in these constructions, and each path uses exactly its assigned positions. In every case the order of nonzero charges is the required alternating one. Translate the combined negative, zero and positive indices to the consecutive odd-position indices beginning at zero. The half-order reduction and the leaf matching lemma turn the resulting orderings into parity templates with the root odd for both starts. This proves the assertion, with the nonpath lower bound by Proposition~\ref{uni:prop:template-one}.
\end{proof}

The last case of the proof specifically uses two separated intervals for one arm of the core. A construction requiring every arm to occupy a single contiguous block would miss this flexibility.

\begin{corollary}[Full binary extensions preserving fullness]\label{cor:full-comb-extension}
Every full binary tree of order $N$ has an induced full binary tree extension of order $O(N^{\log_\varphi2})$ admitting two parity templates. It can be obtained just by growing full binary combs below some of its leaves, and every sufficiently large odd order is possible. For the restricted construction which lengthens only paths below leaves of the internal core until the core satisfies the dyadic-child-order condition, the minimum host order is $2h(H)+1$ for a nonempty internal core $H$, and the Fibonacci thresholds of Theorem~\ref{thm:fibonacci-padding} apply to $H$.
\end{corollary}
\begin{proof}
If the original tree is a singleton, any full binary comb of odd order suffices. Otherwise its internal core $H$ is a rooted binary tree of order $(N-1)/2$. Apply the optimal leaf-path padding of Proposition~\ref{prop:dyadic-padding-recurrence} to $H$. Whenever a path is appended below a core leaf, turn one of the corresponding original full-tree leaf children into a new internal vertex, append two children to it, and continue by growing a chain of such internal vertices with side leaves. This realizes exactly the padded internal core as a larger full binary tree, retaining all original vertices and edges. A new internal core vertex contributes two vertices to the full tree order. For a child subtree having $q$ internal core vertices, the full subtree order is $2q+1$; if $q$ is one less than a power of two, so is $2q+1$. At a full-tree branch with at most one internal child there is a leaf child of order one. At a branch with two internal children the padded core condition supplies the required dyadic child order. Hence the larger full tree itself satisfies Theorem~\ref{thm:binary-dyadic-child}. Its order is $2h(H)+1$, which is optimal in the specified restricted method by the bijection between its core comb lengths and the core path padding. Theorem~\ref{thm:fibonacci-padding} proves the bound, and the flexible core leaf permits any further even increment. No unrestricted lower bound on full binary extensions is implied.
\end{proof}

\begin{theorem}[Full binary trees through order forty-one]\label{thm:full-binary-fortyone}
Every full binary tree of order at most $41$ admits two parity templates in both of which every internal vertex receives an odd label. Its template complexity is one for orders one and three, and two otherwise.
\end{theorem}
\begin{proof}
The singleton is immediate. For each nonsingleton rooted unordered full binary type through order $41$, the accompanying certificate file \texttt{full\_binary41\_certificates.jsonl.gz} records the tree and two explicit permutations of its offsets. The search uses the root-odd cases of Theorem~\ref{thm:full-core-reduction}; correctness of the positive certificates is checked without relying on the search. The independent verifier checks that both offset rows are permutations, every internal vertex has odd actual parity, and every edge has power-of-two difference with odd endpoints whenever the difference exceeds one. These are precisely the parity-template conditions. Completeness is checked inductively by expanding every leaf of every canonical type of the preceding odd order into a parent with two leaf children, and comparing the resulting canonical type set with the supplied set. Conversely, any nonsingleton full binary tree has a deepest internal vertex with two leaf children; contracting that cherry to a leaf gives a preceding-order type. This establishes the completeness check. The numbers of types at orders $35,37,39,41$ are respectively $56{,}011$, $127{,}912$, $293{,}547$, and $676{,}157$, and their cumulative number through order $41$, including the singleton, is $1{,}198{,}025$. The one-template characterization in Proposition~\ref{uni:prop:template-one} gives the claimed exact values.
\end{proof}

The requirement of two templates with all internal vertices odd is established for the path and spider cores and for the certified finite range.

\subsection{The two-branch internal core}

We establish the two-template conclusion with no bound on any of the five chain lengths of a core with two degree-three vertices. To this end we use asymmetric boundary orders for rooted components. Let $H$ be a nonempty rooted tree with at most two children at each vertex, and put
\[
 \sigma(v)=1-\#\{\text{children of }v\}.
\]
Thus $\sum_v\sigma(v)=1$. A positive order is a bijection to consecutive integer indices with dyadic edge differences and with nonzero charges alternating $+1,-1,\ldots,+1$. A negative order, in the sense used here, is an order of the tree augmented by one special leaf attached at a terminal vertex of $H$ (one with no children). Change the charge of this terminal vertex from $+1$ to zero, and give the new leaf charge $-1$. Require dyadic edge differences and nonzero charges $-1,+1,\ldots,-1$. These are exactly the demand patterns in Theorem~\ref{thm:full-core-reduction} for an internal subtree with no special leaf and with one special odd leaf, respectively; the special leaf is one of the original full-tree leaf children of its terminal parent. The charges of internal vertices are taken with their original child orientations.

\begin{lemma}[Boundary orders for one-branch components]\label{lem:signed-one-branch}
If $H$ has at most one vertex with two children, it has a positive order on $0,\ldots,|V(H)|-1$ with its root at index zero or one, and a negative order on $0,\ldots,|V(H)|$ with its root at index zero.
\end{lemma}
\begin{proof}
For a rooted path, use its consecutive order from the root, appending a special leaf at its terminal vertex for the negative order. Otherwise there is a trunk of unary vertices leading to the unique branching vertex $v$, followed by two arms of lengths $b\le c$. First construct the order without the trunk.

For the positive order place $v$ at index one. Use the shorter arm on $\{0,2,\ldots,b\}$, ending at zero. For $b=1,2,3$, the respective arm paths are $(0)$, $(2,0)$ and $(3,2,0)$. For $b\ge4$, traverse $[2,b]$ from two to four by Lemma~\ref{lem:flexible-endpoint}, then jump to zero. The other arm occupies $[b+1,b+c]$ and starts at $1+P(b)$, where $P(b)$ is the least power of two at least $b$. This position lies in the block since $b\le P(b)\le b+c-1$ (for $b=1$ this is immediate). Traverse the block using the flexible path lemma. There is one positive terminal on each side of the negative center, and each join is dyadic.

For the negative order put $v$ at zero, the shorter arm consecutively on $[1,b]$, and extend the longer arm by the special leaf. The extended arm occupies $[b+1,b+c+1]$ and starts at $P(b+1)$. By $c\ge b$ this index lies in the block, and a dyadic path from it exhausts the block. The three nonzero charges are now negative, positive, negative. In either construction put the original unary trunk in a consecutive block immediately before the constructed order, beginning with its root. Its final vertex joins $v$ at difference two for the positive order and one for the negative order. No additional nonzero charges occur. This proves the claimed boundary positions.
\end{proof}

A flexible form of a negative order for the branching vertex itself will be needed. In the following lemma there is no trunk.

\begin{lemma}[Cyclic staircase flexibility]\label{lem:negative-cycle-root}
Let $v$ be the common root of two arms of lengths $b,c\ge1$, and write $y=b+c+2$. There is a negative order of the augmented two-arm tree with $v$ at any index $r\in[0,y-1]$ satisfying
\[
 b\notin \{r-1,r\}\cap\{y-r-2,y-r-1\}.
\]
In particular every index with $2r<y-2$ is available. When $2r=y-2$, the condition holds unless $b=c=r$.
\end{lemma}
\begin{proof}
Use the cyclic order
\[
 0,2,4,\ldots,\text{largest even},\ 
 \text{largest odd},\ldots,3,1
\]
on $0,\ldots,y-1$. Consecutive cyclic indices differ by one or two. From $r$ read the cycle in either direction as $z_0=r,z_1,\ldots,z_{y-1}$. Consider $x=z_b$, $w=z_{b+1}$, $z=z_{b+2}$. If $x$ lies strictly between $r$ and $w$, use the first $b$ steps in this direction as the unextended arm and the $c+1$ steps in the opposite direction as the extended arm. The two endpoints are $x,w$, respectively. If instead $z$ lies strictly between $r$ and $w$, use the first $b+1$ steps as the extended arm and the $c$ opposite steps as the unextended arm. In both situations the arms together use every position and the unextended positive endpoint is strictly between the negative center and the new negative endpoint. Thus the order is negative.

Choose the direction which visits all positions above $r$ before those below $r$ (follow the even increasing or odd increasing part of the cycle, as appropriate). In that direction either all of $x,w,z$ are on the same side of $r$, or the three positions straddle the unique crossing from above $r$ to below $r$. In the former case at least one of $x,z$ is strictly nearer $r$ than $w$: on either side, the labels run monotonically or turn at the extreme furthest from $r$. The only possible failure is therefore at the crossing between steps $y-1-r$ and $y-r$, i.e., $b\in\{y-r-2,y-r-1\}$. At a boundary there is no crossing. In the opposite direction the same argument, with positions below $r$ visited first, gives a possible failure only at $b\in\{r-1,r\}$. One of the directions must work under the stated condition. The two particular assertions follow by comparing the smallest element of the second set with the largest element of the first; at equality their intersection is $\{r\}$, and $y=b+c+2$ then forces $b=c=r$.
\end{proof}

\begin{theorem}[Negative boundary order for two-branch rooted components]\label{thm:negative-two-branch}
Every rooted tree $H$ with at most two children per vertex and at most two vertices having two children has a negative order with its root at index zero.
\end{theorem}
\begin{proof}
Lemma~\ref{lem:signed-one-branch} settles the cases of zero or one branching vertex. A unary trunk above the first branching vertex may be placed consecutively before the negative order constructed below, because its last vertex joins the branching vertex at difference one and the trunk charges are zero. Thus suppose the root $u$ itself branches. One child leads along a path $A$ of length $a$ (counting its vertices, not $u$), the other through $L\ge0$ unary vertices to a second branching vertex $v$. The two arms below $v$ have lengths $b,c$. Put
\[
 k=L+1+b+c,\qquad y=b+c+2,\qquad p=P(a+1),\qquad q=P(k+1).
\]
The child subtree containing $v$ has order $k$. Put $u$ at zero. The enlarged order has indices $0,\ldots,a+k+1$.

If $q\le k+a+1$, put the child subtree of order $k$ in $[1,k]$ using the positive order of Lemma~\ref{lem:signed-one-branch}; its first root has difference one or two from $u$. Extend $A$ by the special leaf and place it in $[k+1,k+a+1]$, starting at $q$ and exhausting the block by a dyadic path. The sequence of nonzero charges is $-,+,-,+,-$.

Suppose henceforth $q>k+a+1$. Since $q\le2k$, this implies $a\le k-2$, and $q/2\ge a+1$. In particular
\[
 p\le q/2\le k,\qquad a\ge p/2.
\]
We now extend an arm below $v$ rather than $A$. If $L\ge1$ and $p\le a+L$, put $A$ consecutively on $[1,a]$ and the unary connector vertices on $[a+1,a+L]$, starting at $p$. End this connector path at $a+L$ if $p<a+L$, at $a+L-1$ if $p=a+L$ and $L\ge2$, or at its sole vertex if $L=1$. Each indicated traversal follows from the flexible path lemma (with reversal or reflection). Put $v$ at $a+L+1$ and use the negative one-branch order on the remaining block. The connector joins it at difference one or two, and the signs are $-,+,-,+,-$.

It remains that $L=0$ or $p>a+L$. Write $h=p-a-1$, so $0\le h\le p/2-1$. When $L=0$, place $A$ on $[1,a]$ and put $v$ at $p$, in the last block $[a+1,a+k+1]$ of length $y=k+1$. Its relative index is $h$. Since $2h\le p-2<y-2$, Lemma~\ref{lem:negative-cycle-root} gives the required negative order of this block with $v$ at $p$.

For $L\ge1$ we have $L\le h\le a-1$. Place the $L$ unary connector vertices on $[1,L]$, starting at two and ending at one if $L\ge2$, or using the singleton one if $L=1$. The first connector edge from $u$ is dyadic. Use $A$ on $[L+1,L+a]$ starting at $P(L+1)\le 2L\le L+a$. Then the last connector vertex at one can join $v$ at $p+1$. The final block begins at $L+a+1$ and has length $y=k-L+1$. The index of $v$ relative to this block is
\[
 r=p-L-a=h-L+1\ge1,\qquad
 2r\le p-2L,\qquad y-2\ge p-L-1.
\]
If $L\ge2$, these bounds imply $2r<y-2$, so $v$ is in the last block and Lemma~\ref{lem:negative-cycle-root} applies. If $L=1$, the same strict inequality holds unless $k=p$ and $a=p/2$. In that equality case $2r=y-2$, so the cyclic ordering still works unless $b=c=r=a-1$.

The sole remaining configuration has $L=1$, $a=p/2$ a power of two with $a\ge2$, and $b=c=a-1$. Put $A$ consecutively on $[1,a]$, the sole unary connector vertex at $2a$, and $v$ at $2a+1$. For the extended arm below $v$, use the sequence
\[
 2a-1,2a-2,\ldots,a+1,3a+1;
\]
for the other arm, use $2a+2,\ldots,3a$. These have respectively $a$ and $a-1$ vertices. The join from $u$ to the connector is $2a$, the join from $v$ to the first extended-arm vertex is two, and the jump to its final vertex is $2a$. All other differences are one. Together the paths and the centers exhaust $[0,3a+1]=[0,a+k+1]$. The positive endpoint of $A$ is followed by the negative $v$, the positive unextended endpoint, and the negative special endpoint. This gives the same alternating sequence as before, with $u$ first. The proof covers all cases.
\end{proof}

\begin{theorem}[All full binary trees with two-branch internal core]\label{thm:full-double-spider}
Let $T$ be a full binary tree whose internal core has exactly two vertices of degree three. There exist two parity templates for $T$, with no restriction on the connector length, exterior arm lengths or location of the original root. In particular
\[
 \tau(T)=2.
\]
The even-start template can always be taken with all internal vertices odd. The odd-start template can be taken with all internal vertices odd when the root is an endpoint of the core, and with just the root even when the root is in the interior of the core.
\end{theorem}
\begin{proof}
Let $u,v$ denote the degree-three vertices of the internal core $H$. They are joined by a nonempty path of edges, and each has two exterior arms, all of positive length. Since the original root has at most two core children, it is neither $u$ nor $v$.

For an even start require every internal vertex odd, and use the positive charge condition of Theorem~\ref{thm:full-core-reduction}. If the root lies strictly inside the connector, its two child components each have one branching vertex. Place the root at index zero and place these positive orders to its left and right, reflecting the left order. The two joins have difference one or two by Lemma~\ref{lem:signed-one-branch}. The nonzero signs of the reflected component still alternate from positive to positive, as do those of the right component. With the negative root between them, the combined sign sequence is positive, negative, positive, negative, positive, negative, positive.

Otherwise the root lies on an exterior arm $A$ at $u$ (exchange $u,v$ if necessary); let $B$ be the other arm at $u$. The component through the connector toward $v$ has one branching vertex. Put $u$ at zero, and its connector component on positive indices using the positive boundary order. Put $A$ and $B$ on negative indices as follows. If the root is the endpoint of $A$, its entire arm has zero charge and the other arm has just one positive charge. Use the two-arm packing from the proof of Theorem~\ref{thm:full-spider-core}, reflected onto negative indices. If the root is strictly inside $A$, its charge is negative, and both arm endpoints are positive. The four-case positive-side construction in the interior-root case of Theorem~\ref{thm:full-spider-core}, with these two arms in place of $A,C$, gives precisely the required $+,-,+$ sequence; reflect it onto the negative indices. Reflection preserves this sequence. The center $u$ is negative and the connector component has the sequence $+,-,+$. The concatenation is alternating with positive first and last signs in either case. All joins have dyadic differences. Translation to consecutive odd-position indices and the matching criterion give the even-start template.

For an odd start, first suppose the original root is an endpoint of $H$. With the original orientation there are exactly two vertices with two core children. By Theorem~\ref{thm:negative-two-branch} we obtain a negative order of $H$ plus one chosen odd leaf, with the root odd, as required by the root-odd row of Theorem~\ref{thm:full-core-reduction}.

If the root is in the interior of $H$, it has two core children. Choose the root even, suppress it and consider the two rooted components in its original children, joined by the distinguished edge between the children. Each rooted component has at most two branching vertices. Use Theorem~\ref{thm:negative-two-branch} separately in them, selecting one special odd leaf in each. Place the two negative orders consecutively, reflecting the first so that their respective child roots are consecutive at the cut $s$. The distinguished edge has difference one. In the first block the charge partial sums are in $\{-1,0\}$ and the final sum is $-1$. In the second block, measured in the whole order, they are in $\{-2,-1\}$ and finish at $-2$. These are exactly the odd-start, root-even conditions of Theorem~\ref{thm:full-core-reduction}. Restoring the root at the reserved even slot and matching the even leaves completes the parity template. All other internal vertices are odd. Finally the core has degree-three vertices, so $T$ is not a path, and Proposition~\ref{uni:prop:template-one} rules out a single template.
\end{proof}

\begin{corollary}[Odd-start templates for separated branching cores]\label{cor:odd-separated-core}
Let $T$ be a nonsingleton full binary tree such that in each of its two root child subtrees the internal core contains at most two vertices with two internal children. Then $T$ has an odd-start parity template with its root even and all other internal vertices odd. In particular this applies to certain cores with as many as four degree-three vertices, and to all root placements for a core with at most two such vertices.
\end{corollary}
\begin{proof}
For each nonempty child core use the negative boundary order of Theorem~\ref{thm:negative-two-branch}, making one of its original terminal leaf children special. If a root child is already a leaf of $T$, use that single vertex as the special odd leaf; its demand is zero, so its charge is $-1$ and its negative order is the singleton. Reflect the first block and concatenate with the second, placing the child roots at consecutive odd-position indices. This gives the same reserved-edge partial sums as in the proof of Theorem~\ref{thm:full-double-spider}. The odd-start, root-even row of Theorem~\ref{thm:full-core-reduction} completes the template.
\end{proof}

The last corollary is a one-parity conclusion, not a two-template assertion for all four-branch cores. For the full two-template question, Theorems~\ref{thm:full-spider-core} and~\ref{thm:full-double-spider} together settle the class of internal cores with at most two degree-three vertices.

\subsection{Positive boundary access and branching separators}

The preceding negative boundary theorem is complemented by a positive one. In positive orders, a root having two children cannot be at a boundary, since the first and last nonzero charges must be positive. The relevant boundary condition is instead that the root index plus one is a power of two. This enables concatenation along a branching separator even when a component has two branching vertices.

\begin{lemma}[Adjacent prescribed endpoints]\label{lem:dyadic-adjacent-endpoints}
An interval of integer indices admits a dyadic path through all its indices from $x$ to $x+1$ for any adjacent pair in the interval, except when the interval has four indices and the pair consists of the middle two.
\end{lemma}
\begin{proof}
Split the interval into the left block ending at $x$ and the right block beginning at $x+1$, of lengths $l,t$. Use the flexible path lemma on the left from $x$ to $x-d$, and on the right from $x+1+e$ to $x+1$. For a singleton the corresponding $d$ or $e$ is zero; otherwise it can be any positive integer at most the block length minus one. If both blocks have length at least two and one has length at least three, choose $d+e=3$, so the join has difference four. If at least one block is a singleton, choose the other displacement one or zero as appropriate. The only excluded case is $l=t=2$; in the four-index dyadic graph neither ordering of the two remaining indices joins the prescribed middle endpoints. This proves the assertion.
\end{proof}

\begin{lemma}[Positive flexibility at a two-arm center]\label{lem:positive-flexible-y}
For two arms of lengths $b,c\ge1$ with common root $v$, every interior position $r\in[1,b+c-1]$ is the root index of a positive order on $0,\ldots,b+c$.
\end{lemma}
\begin{proof}
Take $b\le c$ and, by reflecting the desired order if necessary, assume $2r\le b+c$. The signs are positive at the two terminals and negative at $v$, so it suffices that the terminal of one arm lie below $r$ and the terminal of the other above $r$.

If $r\le b$, use the $b$-arm on $[0,b]\setminus\{r\}$, ending at zero. If $r=b$, descend consecutively; if $r<b$, traverse $[r+1,b]$ from $r+2$ to $r+1$ (or its singleton if appropriate), then jump two to $r-1$ and descend to zero. The first edge from $v$ is dyadic. Use the $c$-arm in $[b+1,b+c]$ starting at $r+P(b+1-r)$; this index is in the block since $c\ge b+1-r$. Exhaust that block by the flexible path lemma.

Now let $r>b$, put $l=r-b$, and set $p=P(b+1)$. If $r<p$, place the shorter arm on $[0,b-1]$ starting at $r-p/2$, which is in that block since $b\ge p/2$ and $r<p$. The longer arm starts at $r-2$ and traverses $[b,r-1]$ ending at $r-1$ (use just $r-1$ if $l=1$). It jumps two to $r+1$ and then uses $[r+1,b+c]$ consecutively.

If $r\ge p$, put the shorter arm on $[r-b,r-1]$ decreasingly. The longer arm starts at $r-p$ in $[0,l-1]$, exhausts this prefix, and ends at $e=l-1$ unless its start is already $l-1$ and $l\ge2$, in which case end at $e=l-2$. Join to $e+P(r+1-e)$ in $[r+1,b+c]$ and exhaust the latter block. Indeed $r+1-e$ is $b+2$ or $b+3$; in the second case $p=b+1$ is a power of two. Consequently $P(r+1-e)\le2b+2$. The right block has length $b+c-r\ge r\ge b+1$, so the join lands within it. In all cases the two terminal signs flank the root sign, every label is used, and all claimed edges are dyadic.
\end{proof}

\begin{theorem}[Positive boundary order for two-branch rooted components]\label{thm:positive-two-branch-port}
Every nonempty rooted tree $H$ with at most two children per vertex and at most two vertices having two children has a positive order whose root index $r$ satisfies
\[
                         r+1=2^j\qquad(j\ge0).
\]
Together with Theorem~\ref{thm:negative-two-branch}, this gives both signed boundary orders throughout the two-branch class.
\end{theorem}
\begin{proof}
Zero or one branching vertex is covered by Lemma~\ref{lem:signed-one-branch}. A unary trunk above the first branching vertex can be restored consecutively before a positive order of the rest: its last index is exactly the preceding exterior index, so it joins the accessible root dyadically. We may therefore assume the root $u$ branches. Its simple child arm $A$ has length $a\ge1$; its other child subtree $C$ has $L\ge0$ unary vertices leading to a second branching vertex $v$, followed by arms of lengths $b,c$. Write
\[
 k=|V(C)|=L+1+b+c,\qquad p=P(a+1),\qquad q=P(k+1).
\]
All indices run from zero to $a+k$. We will place the terminal of $A$ on one side of $u$ and all three nonzero charges of $C$ on the other side, guaranteeing the positive sequence.

If $a+1$ is a power of two, put $u$ at $a$, place $A$ decreasingly in $[0,a-1]$, and use the positive boundary order of Lemma~\ref{lem:signed-one-branch} on $[a+1,a+k]$.

Next suppose $q\le a+k-1$. Put $u=q-1$ and $l=q-1-k\ge0$. Normally put $C$ on $[l,q-2]$ by the reflected positive boundary order, whose root has difference one or two from $u$. If $l=0$, use $A$ consecutively in $[q,a+k]$. If $l\ge2$, give $A$ the sequence consisting of $q$, a path through $[0,l-1]$ from zero to one, then the consecutive suffix $q+1,\ldots,a+k$. Its two detour joins have difference $q$. Its endpoint is right of $u$, and its other vertices have zero charge. There is room for both suffix positions since $q\le a+k-1$.

For $l=1$, put $C$ instead on $[0,k-1]=[0,q-3]$ and give $A$ the sequence $q-2,q,q+1,\ldots,a+k$. If $C$ has a unary trunk, reflect its positive order to put its root at $q-3$, giving a join of difference two. Otherwise $C$ is a two-arm path with root $v$; place $v$ at $q-5$ using Lemma~\ref{lem:positive-flexible-y}, giving difference four from $u$. This is an interior index because $k=q-2\ge3$ and hence $q\ge8$. All these left-component constructions have accessible root $u=q-1$.

It remains that $q\ge a+k$ and $a+1$ is not a power of two. As $q\le2k$, either $a=k$ and $q=2k$ (so $a$ is dyadic), or $a<k$ and $p\le q/2\le k$. In this range we will put the positive terminal of $A$ before $u$, and $C$ after it in the order of nonzero signs.

If $a$ is a power of two, then $a\ge2$ and $k\ge4$ by the preceding alternatives. Put $u=a-1$ and give $A$ the path $a,a-2,a-3,\ldots,0$. The $C$ block is $[a+1,a+k]$. If $L\ge1$, its boundary root at $a+1$ gives a join of difference two; if $L=0$, use Lemma~\ref{lem:positive-flexible-y} with relative root index two, giving a join of difference four. In each case $u$ has the required boundary access.

We may now suppose neither $a$ nor $a+1$ is dyadic. Thus $a\ge5$, $p=P(a)$ and $a+2\le p\le2a-2$, with $k\ge p$. Put $u$ at one. When possible, use the folded path of Lemma~\ref{lem:signed-one-branch} on $\{0,2,\ldots,a\}$ for $A$, ending at zero.

If $L=0$, the remaining block $[a+1,a+k]$ has center $v$ at $p+1$, with relative index $p-a$ strictly interior. Lemma~\ref{lem:positive-flexible-y} completes it. If $L\ge1$ and $p\le a+L-1$, put the unary vertices on $[a+1,a+L]$ starting at $p+1$. Finish at $a+L$ if the start is not the last vertex; otherwise finish at $a+L-2$. The latter case has $L\ge3$ since $p\ge a+2$. The center $v$ is at $a+L+2$ in the positive boundary order of its two arms, so these connector joins are of difference two or four.

The last case has $1\le L\le p-a\le a-2$. Put the unary connector on $[2,L+1]$ starting at three and ending at two (or the singleton two). For $A$ use $[L+2,L+a]$ followed by zero. Set $e=P(L+2)\le2(L+1)\le L+a$. If $e<L+a$, traverse that interval from $e+1$ to $e$ using Lemma~\ref{lem:dyadic-adjacent-endpoints}. The first jump from $u=1$ and the last jump to zero are then both $e$. The excluded four-index middle pair can occur here only for $a=5,L=1$; in that case traverse $[3,6]$ from three to four and jump to zero. If $e=L+a$, equality in the displayed bounds forces $a=L+2$, $e=2(L+1)$, and hence $L+1$ dyadic. Traverse from $L+2$ to $e$ and then zero, with dyadic joins again. This accounts for every index below the final block and puts the terminal of $A$ at zero.

The remaining two-arm block $[L+a+1,a+k]$ has length $y=k-L$. Set $v=p+2$, so it joins the connector endpoint two by a dyadic edge. Its relative index is $p-L-a+1\ge1$ and is at most $y-2$, since $k\ge p$ and $a\ge5$. Lemma~\ref{lem:positive-flexible-y} gives its positive order. Thus the signs are alternating throughout and each construction satisfies the asserted power-of-two access for $u$. Restoring any unary trunk finishes the proof.
\end{proof}

\begin{theorem}[Two templates across a branching separator]\label{thm:full-branch-separator}
Let $T$ be a full binary tree, with original root $u$ having two internal children. Suppose each rooted internal child core has at most two vertices with two children. Then $T$ admits both parity templates, and $\tau(T)=2$. The statement permits up to four vertices of degree three in the internal core, with no restrictions on the lengths of its chains.
\end{theorem}
\begin{proof}
For an even start put the root at compressed odd index zero. On the negative and positive indices put the two positive boundary orders from Theorem~\ref{thm:positive-two-branch-port}, reflecting the first. The power-of-two access conditions ensure both root edges are dyadic. Each child core has its signs alternating from positive to positive, while the root is negative. The entire sign sequence is therefore positive and the exact matching criterion of Theorem~\ref{thm:full-core-reduction} gives an even-start template with every internal vertex odd. The odd-start template follows from Corollary~\ref{cor:odd-separated-core}, with the root even and the remaining internal vertices odd. There are at least two internal children and hence $T$ is not a path. The one-template characterization gives $\tau(T)=2$.
\end{proof}

\begin{corollary}[Three-branch cores with connector roots]\label{cor:full-three-connector}
Every full binary tree whose internal core has three degree-three vertices and whose root is strictly inside either connecting path satisfies $\tau(T)=2$. In addition, every such tree rooted anywhere on one of the four exterior arms at the two end branching vertices has an even-start template with all internal vertices odd.
\end{corollary}
\begin{proof}
The three branching vertices form a chain in the suppressed core. A root strictly inside either connector separates one branching vertex from the other two, so Theorem~\ref{thm:full-branch-separator} applies. For a root on an exterior arm at an end branching vertex $u$, use the same even-start construction as in Theorem~\ref{thm:full-double-spider}: put $u$ at zero, the two exterior arms on the negative indices by the two-arm packing or the interior-root construction of Theorem~\ref{thm:full-spider-core}, and the connector component on the positive indices by Theorem~\ref{thm:positive-two-branch-port}. The latter has two branching vertices; all signs of its positive order concatenate correctly with the negative sign at $u$ and the positive or positive-negative-positive sequence of the exterior arms. All joins are dyadic, so the half-order criterion supplies the claimed template.
\end{proof}

For the remaining three-branch root placements, the following sufficient conditions already give unbounded families with both templates.

\begin{corollary}[Exterior roots with a dyadic landing or connector buffer]\label{cor:full-three-outer-buffer}
In the three-branch core of Corollary~\ref{cor:full-three-connector}, let the root lie on an exterior arm at an end branching vertex $u$. Let $a$ be the length of the other exterior arm at $u$, and let the connector child component toward the other two branching vertices have order $k$, with $L$ unary vertices before its first branching vertex. If either
\[
          P(k+1)\le k+a+1
          \qquad\text{or}\qquad
          P(a+1)\le a+L,
\]
then $T$ has both parity templates and $\tau(T)=2$.
\end{corollary}
\begin{proof}
The even-start template is supplied by Corollary~\ref{cor:full-three-connector}. For the odd start we first give a negative boundary order of the inward rooted component starting at $u$, with $u$ at zero. Under the first condition put the connector component in $[1,k]$ using Theorem~\ref{thm:positive-two-branch-port} and extend the other exterior arm by a special leaf. Its augmented block $[k+1,k+a+1]$ has a power of two, from which a dyadic path exhausts that block. The signs after $u$ are a positive order and then a negative endpoint.

Under the second condition put the other exterior arm consecutively on $[1,a]$ and the $L$ unary connector vertices on $[a+1,a+L]$ starting at $P(a+1)$. End at $a+L$ or, if the start is the last vertex and $L\ge2$, at $a+L-1$; a singleton is immediate. Use the negative two-branch boundary order from Theorem~\ref{thm:negative-two-branch} on the rest of the connector component, with its first branching vertex at $a+L+1$. Its join to the unary connector is of difference one or two. The signs after $u$ now consist of a positive endpoint and a negative order. In either case the complete inward order is negative and its root is at zero. Restore any unary trunk above $u$ consecutively.

If the original root is the arm endpoint, this is a negative order of the whole internal core, giving the root-odd template. If it is an interior arm vertex, suppress it in the odd-start core, make the outward child path negative by extending its terminal, and use the just-constructed negative boundary order on the inward child. Reflect one order and concatenate at the reserved cut exactly as in Corollary~\ref{cor:odd-separated-core}. This supplies the root-even template. The exact template complexity follows because $T$ is not a path.
\end{proof}

The separator theorem removes all chain-length restrictions for connector-interior roots of three-branch cores and for balanced two-plus-two splits of four-branch cores. It does not assert full two-template classification for three-branch cores with arbitrary exterior roots; the middle exterior arm is settled below in Theorem~\ref{thm:middle-arm-complete}, while the end-arm odd-start problem requires additional conditions.

\section{Three-branch internal cores: balanced and unbalanced profiles}\label{nav:sec:three-branch-binary}

\begin{lemma}[Complete negative flexibility at a two-arm center]\label{lem:negative-flexible-y-complete}
Let two arms of lengths $b,c\ge1$ have common root $v$. After adjoining a special leaf to the terminal of one arm, a negative order on $0,\ldots,b+c+1$ exists with $v$ at any prescribed index, except for $b=c=1$ and root index one or two.
\end{lemma}
\begin{proof}
Use Lemma~\ref{lem:negative-cycle-root} whenever its sufficient condition holds. Otherwise take $b\le c$ and reflect so that $2r\le b+c+1$. The intersection condition in that lemma leaves only $b=c=r$ or $c=b+1$ and $r=b+1$. In both cases extend the longer arm (either arm if equal).

If $b=c=r=t\ge2$ and $q=P(t+2)\le2t+1$, traverse the left interval $[0,t-1]$ ending at $e=2t+1-q$, which lies in that interval. Start at $t-1$ unless $e=t-1$, when start at $t-2$. Jump from $e$ to $2t+1$ to finish the extended arm. The other arm uses $[t+1,2t]$ consecutively. Thus the two terminal signs lie to the right of the negative center, in the order positive, negative.

The remaining equal-arm case has $t+1$ a power of two. For $t\ge3$, traverse $[0,t-1]$ from $t-2$ to $t-1$, then jump to $2t$ for the extended arm. The other arm uses
\[
  t+1,t+2,\ldots,2t-3,\ 2t+1,\ 2t-1,\ 2t-2
\]
if $t\ge4$; for $t=3$ use $7,5,4$. Its endpoint precedes $2t$. All joins are dyadic, including the initial edge from the center. If $c=b+1$ and $r=b+1$, set $n=b+c+2$ and $e=n-1-P(b+2)\in[0,b]$. Traverse $[0,b]$ from $b$ to $e$ (from $b-1$ if $e=b$), then jump to $n-1$; the other arm uses $[b+2,n-2]$. Again the signs are correct.

For $b=c=1$, a negative order with center at one would require the positive endpoint at two and the special negative endpoint at three; the extended arm's intermediate vertex would be zero, at nondyadic distance three from its terminal. Reflection rules out index two. The boundary positions are available by Lemma~\ref{lem:signed-one-branch}. This proves the exact statement.
\end{proof}

\begin{lemma}[A positive two-arm order with one separated index]\label{lem:positive-y-hole}
For a power of two $s\ge4$, let two arms have lengths $d,e\ge1$ with $d+e=s-1$. They admit a dyadic order with their center at $s$ on the set
\[
                          \{1\}\cup[s,2s-2],
\]
with the two positive terminal signs on opposite sides of the center.
\end{lemma}
\begin{proof}
Take $d\le e$. If $d\ge2$, put the shorter arm on $[s+1,s+d-1]$ followed by one: start at $s+2$ and end at $s+1$ in the interval if it has at least two positions, otherwise use its singleton. The last jump to one has difference $s$. The other arm uses $[s+d,2s-2]$ starting at $s+P(d)$, which belongs to the block as $d\le(s-1)/2$. If $d=1$, put that arm at $s+2$. For $s=4$ the other arm uses $s+1,1$; for $s\ge8$, traverse $[s+3,2s-2]$ from $s+4$ to $s+3$, then use $s+1,1$. All edges have dyadic differences, and the terminal one is below the center while the other is above it.
\end{proof}

\begin{theorem}[Negative boundary order for balanced three-branch components]\label{thm:negative-balanced-three}
Let $H$ be a rooted tree with at most two children at each vertex and exactly three vertices with two children. Suppose that, below the first branching vertex, each of its two child subtrees contains exactly one branching vertex. Then $H$ has a negative order with its root at index zero, without restrictions on any chain lengths.
\end{theorem}
\begin{proof}
As before a unary trunk above the first branching vertex $u$ may be placed consecutively before an order with $u$ at zero. Suppose therefore $u$ is the root. Denote its child components by $A,B$, of orders $s\le k$, with respectively $a,b$ unary stem vertices before their branching centers. Their two-arm parts have positive signs at the terminals and negative signs at the centers. We shall place the signs of $A$ in a positive sequence and those of the augmented $B$ in a negative sequence, in that order after the negative $u$. All stem vertices are neutral. Put
\[
 p=P(s+1),\quad h=p-s-1,\quad y=k-b+1.
\]
The full augmented interval is $[0,s+k+1]$, and the augmented two-arm part of $B$ has $y$ positions.

If $b=0$, put the positive boundary order of $A$ on $[1,s]$ and the negative order of $B$ on $[s+1,s+k+1]$ with relative root index $h$. Lemma~\ref{lem:negative-flexible-y-complete} applies since $0\le h\le s-1\le k-1$; for $k=3$ we have $s=3,h=0$. The join from $u$ to the root of $B$ has difference $p$. If $b>h$, again put $A$ first. Place the stem of $B$ on $[s+1,s+b]$ starting at $p$, ending at $s+b$ if possible and at $s+b-1$ if the start is already the last index and $b\ge2$ (a singleton is immediate). The negative two-arm order in the remaining block begins with its center, so the stem joins it at difference one or two.

Henceforth $1\le b\le h$. Write
\[
 D=p/2,\quad G=P(b+1),\quad t=G-b-1.
\]
Then $D\le s$, $b\le D-1$, $G\le D\le s$, and $0\le t\le b-1$. Most of the constructions will put the two-arm part of $B$ on the final block $[b+s+1,s+k+1]$, and join its stem endpoint one to center $1+p$, which has relative index
\[
                         r_B=h-b+1\in[1,y-1].
\]
We call this landing exceptional if $y=4$ and $r_B$ is one or two, the only obstruction to Lemma~\ref{lem:negative-flexible-y-complete}. For an exceptional landing $k=b+3$. Write $s=D+x$, $k=D+z$; the inequalities above give $0\le x\le z\le2$, and $r_B=3-x-z$. In particular $z\ge1$. When $b<3$, the only such configurations have $b=2,k=5,s=4$ or $5$.

We first dispose of the small case $b=2,k=5,s\in\{4,5\}$ uniformly. In the following table $d,e$ are the ordered arm lengths of $A$, with $d\le e$. The order vectors list the indices of $u$, the $a$ stem vertices of $A$ from its root, its branching center, its two arms in path order, the two stem vertices and center of $B$, its two unit arms, and the special leaf at the end of the first arm of $B$:
\[
\begin{array}{c c c|l}
a&d&e&\text{indices}\\\midrule
0&1&2&0,4,3,5,6,1,2,10,8,9,7\\
0&1&3&0,2,4,3,5,1,8,7,11,10,9,6\\
0&2&2&0,2,6,4,10,9,8,7,5,3,1,11\\
1&1&1&0,4,5,3,9,1,2,10,8,6,7\\
1&1&2&0,4,6,5,2,10,1,3,11,9,7,8\\
2&1&1&0,2,4,3,1,5,8,7,11,10,9,6
\end{array}
\]
Each row exhausts its interval, has dyadic differences along the specified paths and joins, and has nonzero signs $-,+,-,+,-,+,-$. These are all possibilities for $A$ at those two orders. Hence we may exclude this case in what follows.

\emph{Case 1: $a=0$ or $a>t$.}
Normally place the stem of $B$ on $[1,b]$, starting at two and ending at one (use the singleton one if $b=1$). If the landing is exceptional, instead start this stem at one and end at $4-r_B$, possible since $b\ge3$ after the small case above. This places the final $B$ center at relative index three. In either instance the final block has an admissible negative order. It remains to place $A$ in $[b+1,b+s]$ with dyadic access to $u$.

If $a=0$ and $t\ge1$, its center goes at $G$, with relative index $t$ strictly interior, by Lemma~\ref{lem:positive-flexible-y}. If $a=0$ and $t=0$, then $b+1=G$ is dyadic. When $s>G$, necessarily $G<D$ (otherwise $b\le h$ would imply $s\le G$), hence $s\ge2G$. Place the center at $2G$ in the $A$ block, with interior relative index $G$. When $s=G$, we have $b=s-1$, $s$ dyadic and $s\ge4$. Replace both the stem and positive block by the following arrangement. Put the stem of $B$ on $2,3,\ldots,s-1,2s-1$; its final jump has difference $s$. Use Lemma~\ref{lem:positive-y-hole} for $A$ with center $s$ on $\{1\}\cup[s,2s-2]$. The remaining $B$ two-arm block begins at $2s$; place the negative center there, adjacent to its stem endpoint. All positive signs of $A$ precede the negative signs of $B$, as required.

Now let $a>t$. The power $G$ belongs to the stem block $[b+1,b+a]$ of $A$. Start that stem at $G$; end at $b+a$ if $G<b+a$, or use the singleton when $a=1$. Put the positive two-arm center at $b+a+2$ (relative index one), giving a join of difference two. If $G=b+a$ and $a\ge3$, end the stem at $b+a-2$ instead, giving a join of difference four. If $G=b+a$ and $a=2$, end the stem at $b+1$ and place the positive center at relative index two of its two-arm block, giving difference four. This is possible when $s-a\ge4$. Otherwise $a=2,s=5$, $G=b+2\le D=4$ forces $b=2$. Use the $A$ stem $4,2$ with center six and terminal indices five and seven, and the $B$ stem $1,3$. The $B$ center goes at $3+p=11$ in its final block beginning at eight, with relative index three. Negative flexibility supplies that block. These assignments exhaust the seven earlier indices; this finishes Case 1.

\emph{Case 2: $1\le a\le t$ and $b\ge a+2$.}
We fold the stems together. Give the $A$ stem the interval $[2,a+1]$ consecutively from two. The $B$ stem uses $[a+2,a+b]$ followed by one. In the interval its first index is $P(a+2)$ and its last is $1+P(a+1)$. Both lie within it by $b\ge a+2$. If $a+1$ is dyadic, the last is the lower boundary and the first is $2(a+1)$, so use the flexible path lemma. Otherwise the two indices are consecutive, and Lemma~\ref{lem:dyadic-adjacent-endpoints} applies. Its excluded middle pair cannot occur: that would require $b-1=4$, hence $b=5$ and $a\le t=2$; the only nondyadic $a+1$ here is three and the adjacent pair begins at the lower boundary. The final jump to one is dyadic, and both stem starts connect to $u$ at zero.

The $A$ two-arm block begins at $a+b+1$; put its center at $a+1+G$, giving difference $G$ from its stem endpoint $a+1$. Its relative index $t+1=G-b$ is interior because
\[
                    s-a\ge G-a=b+t+1-a\ge t+3.
\]
Use positive flexibility there and negative flexibility at the prescribed $B$ landing $r_B$ in the final block.

If that landing is exceptional, modify the folded stems as follows. The relations $k=b+3$, $r_B=3-x-z\in\{1,2\}$ above imply $D\ge8$ or one of the previously excluded small cases (when $D=4,z=2$ we have $t=0$, incompatible with $a\ge1$). Consequently $G=D$, $t=2-z$ and $a\ge1$ force $z=1,a=1,b=D-2\ge6$. Give the sole $A$ stem vertex index one, and the $B$ stem $[2,b+1]$, ending at $4-r_B$. For endpoint two start at four; for endpoint three start at two, using flexible paths. Put the $A$ center at $1+G$, with relative index one in its block starting at $b+2$. Put the $B$ center at relative index three by joining its new stem endpoint with difference $p$. The signs and all other assignments are unchanged.

\emph{Case 3: $1\le a\le t$ and $b=a+1$.}
Here $t=b-1$, $G=2b$, so $b$ is a power of two and $s\ge2b$. Put the $A$ stem consecutively in $[b,2b-2]$, and the $B$ stem on $1,2,\ldots,b-1,2b-1$. Both starts are dyadic and the last jump of the latter stem has difference $b$. Put the $A$ center at $2b+2$, relative index two of its block starting at $2b$, giving a join of difference four. This index is admissible since $s-a\ge b+1$, except possibly $b=2,s=4$. For $B$, join its stem endpoint $2b-1$ to the final block $[b+s+1,s+k+1]$ at distance $P(s-b+2)$. Such a landing exists because the largest available distance is $s+k-2b+2\ge2(s-b+1)$. Negative flexibility applies; a four-position two-arm block here would force $k=b+3$, $s\ge2b$, hence $b=2,k=5$, already covered by the small table. For $b=2,s=4$ outside that table, instead put the $A$ stem at four, center five, terminals three and six, and the $B$ stem at one and two. The remaining block begins at seven and its center goes at $2+p=10$, with relative index three, which is admissible since $k\ge6$.

The cases exhaust $a,b,s,k$. In each, the $A$ nonzero signs occur in positive order, followed by the negative order of $B$ after the initial negative root $u$ (the explicit small rows were checked directly). Every required join is dyadic. This proves the negative order assertion with $u$ at zero; restoring an initial unary trunk preserves it.
\end{proof}

\begin{corollary}[Odd-start templates on the middle exterior arm]\label{cor:full-three-middle-odd}
For a full binary tree with three degree-three vertices in its internal core, every root position on the exterior arm at the middle branching vertex admits an odd-start parity template.
\end{corollary}
\begin{proof}
If the root is the endpoint of this arm, its internal core is precisely a unary trunk above a balanced three-branch component. Theorem~\ref{thm:negative-balanced-three} gives a negative order, hence an odd-start template with all internal vertices odd. If the root is an interior vertex of the arm, its outward child core is a path and its inward child core satisfies that theorem. Choose their negative boundary orders, reflect the first and concatenate at the reserved cut, with the original root even. The exact root-even criterion of Theorem~\ref{thm:full-core-reduction} then gives the required template.
\end{proof}

\begin{theorem}[The middle exterior endpoint and buffered interior]\label{thm:full-three-middle-end}
Every full binary tree with three degree-three vertices in its internal core and root at the endpoint of the middle exterior arm has $\tau(T)=2$, without restrictions on any lengths. The same holds for a root strictly inside that arm if $P(k+1)<k+a$ for either connector component of order $k$, where $a$ is the middle exterior arm length.
\end{theorem}
\begin{proof}
The odd-start template is unconditional by Corollary~\ref{cor:full-three-middle-odd}. For the even start denote the middle branching vertex by $u$ and the two rooted connector components by $C_1,C_2$. Each has one branching vertex. Their positive boundary orders are supplied by Lemma~\ref{lem:signed-one-branch}. The exterior arm of length $a$ has all charges zero if the root is its endpoint, and has one negative interior root and one positive terminal otherwise.

If $P(k+1)\le k+a$ for one of the connector components of order $k$, put that component on $[1,k]$, the exterior arm on $[k+1,k+a]$ starting at the indicated power, $u$ at zero and the other component on the negative side by its reflected positive boundary order. For an endpoint root the exterior arm contributes no signs. For an interior root under the strict inequality, end the exterior arm at $k+a$ by the flexible path lemma, so its negative interior sign precedes its positive terminal. In either case the total sign sequence is positive and the matching criterion applies.

It remains to treat endpoint roots when neither component satisfies the weak inequality. Write $k\le l$ for the component orders; then $P(k+1)>k+a$, so $k>a$ and $p=P(a+1)\le k$. Temporarily regard $u$ with the exterior arm and the smaller connector component as a rooted two-branch tree, with the exterior endpoint charged positive. Use the proof of Theorem~\ref{thm:positive-two-branch-port} in the range $P(k+1)>k+a$: the simple arm endpoint lies before $u$ and all signs of the connector component after it. The root index plus one, denoted $d$, is $a+1$ if $a+1$ is dyadic, $a$ if $a$ is dyadic and $a+1$ is not, and two otherwise. Restore the actual zero charge of the exterior endpoint. The block now has signs $-,+,-,+$.

Prepend the other positive connector component of order $l$ to this block. If it has a unary stem, reflecting its positive boundary order places its root adjacent to the block, at dyadic distance $d$ from $u$. If it is a two-arm path without stem and $l\ge d+2$, place its root at relative index $d$ from its facing boundary by Lemma~\ref{lem:positive-flexible-y}, using reflection. Its join to $u$ then has difference $2d$. Both cases give the required alternating sequence since the prepended block is positive.

The only remaining possibility is $a+1=d$ dyadic and $l=k=d$ (with $d\ge4$). Indeed if $a$ is dyadic with $a+1$ not dyadic, then $k\ge P(a+1)=2a\ge d+2$; if neither is dyadic, $k\ge P(a+1)\ge d+2$. In the case $d=a+1$, $l=d+1$ would satisfy $P(l+1)\le l+a$, contrary to the hypothesis. If either equal-order component has a stem, choose it as the prepended component, already handled. Thus both are two-arm paths. Put $u$ at zero and the first connector component on negative indices by its reflected positive boundary order. On positive indices put the exterior arm on $2,3,\ldots,d-1,2d-1$, whose last jump has difference $d$, and the second component on $\{1\}\cup[d,2d-2]$ by Lemma~\ref{lem:positive-y-hole}, with center at $d$. Both joins onto $u$ are dyadic and the positive arm signs again alternate correctly. This proves the even-start template for every endpoint root. The one-template characterization gives the exact value two throughout the stated class.
\end{proof}

The balanced negative boundary theorem thus treats every odd-start root position on the middle exterior arm. In the other rooted branching profile, the first branching vertex has a simple path child and a two-branch child. The preceding exterior buffer conditions cover part of that profile. The unbuffered middle-interior even-start cases are treated separately in Theorem~\ref{thm:middle-arm-complete}.

\subsection{Flexible negative roots in the unbalanced profile}

The unbalanced rooted three-branch profile has a first branching vertex with a path child and a two-branch child. A useful way to go beyond the two buffer tests of Corollary~\ref{cor:full-three-outer-buffer} is to let the root of the latter child have a prescribed interior index.

\begin{lemma}[A signed detour around a positive component]\label{lem:negative-component-detour}
Let a branching root $v$ have a path child of order $b\ge1$ and another child component of order $K$ admitting a positive boundary order whose root index plus one is a power of two. If
\[
                         P(K+2)\le b+K+1,
\]
then there is a negative order of the augmented tree with $v$ at any prescribed index $r$ satisfying $0\le r\le b$. The reflected indices $b+K+1-r$ are also available.
\end{lemma}
\begin{proof}
Use the positive boundary order on $[r+1,r+K]$; its root connects to $v=r$ by the defining power-of-two access. Extend the simple path by the special leaf. Give that path the lower interval $[0,r-1]$ and the upper interval $[r+K+1,b+K+1]$, ending in the upper interval. For $r=0$ just start the path at $P(K+2)$ in its upper block. Otherwise the minimum difference between the two intervals is $K+2$ and the maximum is $b+K+1$; every intermediate difference is attained. Choose endpoints of this cross-interval jump at difference $P(K+2)$. Traverse the lower interval to the chosen endpoint from $r-1$, or from $r-2$ if it must end at $r-1$ and has at least two vertices. Then make the jump and exhaust the upper interval by the flexible path lemma. The upper interval is nonempty because $r\le b$. The signs are the negative root, the positive component, and the negative terminal. All assignments are dyadic; reflection preserves the alternating signs.
\end{proof}

\begin{theorem}[Negative two-branch orders with prescribed root indices]\label{thm:negative-flexible-two}
Let the first branching vertex $v$ itself be the root of a two-branch component, with a simple child arm of length $b$ and another child component of order $K=L+1+d+c$, consisting of $L$ unary stem vertices followed by a branching center with two arms of lengths $1\le d\le c$. The augmented negative order has $n=b+K+2$ indices. It exists with $v$ at the following prescribed indices $r$, as well as their reflections $n-1-r$:
\begin{enumerate}
\item every $0\le r<b$, and also $r=b$ if $L\ge1$ or $P(K+2)\le n-1$;
\item $r=b$ when $L=0$ and either $b\ge2$, $P(d+5)\le d+c+4$, or $b=1$, $P(d+5)\le d+c+3$;
\item certain indices $r>b$, as follows. Put $\lambda=r-b+1$, assume $P(b)\le r$ and $L\ge\lambda$, and define
\[
 x=r-P(b),\quad e=\begin{cases}\lambda-1&x\ne\lambda-1,\\\lambda-2&x=\lambda-1.\end{cases}
 \qquad m=L-\lambda,\quad y=K-L+1.
\]
If $m>0$, require that either $[r+2-e,r+1+m-e]$ or $[n-m-e,n-1-e]$ contain a power of two. If $m=0$, require that a power of two from $e$ lands in $[r+2,n-1]$ at an index admissible for the negative two-arm order on that block (all indices except the two interior indices of a four-position block).
\end{enumerate}
\end{theorem}
\begin{proof}
The index zero is Theorem~\ref{thm:negative-two-branch}; Lemma~\ref{lem:negative-component-detour} applies if $r\le b$ and $P(K+2)\le n-1$. Suppose $0<r<b$ and $Q=P(K+2)>n-1$. Set $\beta=b-r\ge1$ and $p=P(\beta+1)$. Since $Q\le2(K+1)$ we have $b\le K$, whence $p\le Q/2\le K+1$. We shall make the simple arm positive and extend a terminal below the second branch for the negative order there.

If the stem is absent, put the simple arm on $[0,b]\setminus\{r\}$. Traverse $[0,r-1]$ from $r-2$ to $r-1$ (or its singleton), jump two to $r+1$ and increase consecutively to $b$. The terminal is greater than $r$. Put the remaining negative two-arm order on $[b+1,n-1]$ with center at $r+p$, relative index $p-\beta-1\in[0,K]$. Complete negative flexibility (Lemma~\ref{lem:negative-flexible-y-complete}) applies except possibly for $K=3$, in which case $d=c=1$, $b\le3$. Its sole excluded landing in $0<r<b$ is $b=3,r=1$. For that case give $v$ index one, the simple arm extended by the special leaf the successive indices $0,4,6,7$, and the other center and its two terminal vertices indices $3,2,5$. These exhaust $[0,7]$ and give the signs $-,+,-,+,-$.

If $L\ge1$ and $p\le\beta+L$, use the same folded positive simple arm on $[0,b]\setminus\{r\}$. The stem block $[b+1,b+L]$ contains the landing $r+p$. Traverse from there to its last index, or its penultimate index if the last is the starting point and the block has length at least two. The negative two-arm order on the remaining block begins at its center, joined by difference one or two.

If $L\ge1$ and $p>\beta+L$, put the stem on $[r+1,r+L]$ starting at $r+2$ and ending at $r+1$ (or the singleton). The simple arm uses $[0,r-1]$ and $[r+L+1,b+L]$. The minimum difference across these two blocks is $L+2$ and the maximum $b+L$. Since $L\le\beta-1$, we have $P(L+2)\le2(L+1)\le b+L$. Traverse the first from a vertex at distance one or two from $r$ to an endpoint of such a jump, and exhaust the second after the jump. Its positive terminal is above $r$. Set the second center to $r+1+p$ in the remaining block $[b+L+1,n-1]$, at relative index $p-\beta-L$, which is positive and at most $K-L$. The only forbidden landing would require $K=L+3$, $p\le L+4$ and $p>\beta+L$. With $L\ge1$, $p=P(\beta+1)\le2\beta$, these inequalities allow an interior four-position exception only when $\beta=2,L=1,K=4$. But $b\ge3$ then implies $P(K+2)\le b+K+1$, contrary to the present case. Thus negative flexibility applies. This completes the strict range $r<b$.

Now suppose $r=b$ and $L\ge1$. When $b\ge2$ reserve the low index $b-2$ for the first stem vertex. The simple arm exhausts the other $b-1$ low positions followed by $b+1$. For $b=2,3$ use respectively $1,3$ and $2,0,4$; for $b\ge4$ traverse $[0,b-3]$ from $b-4$ to $b-3$ and then use $b-1,b+1$. The stem at $b-2$ joins $v$ at distance two, then jumps four to $b+2$, its next vertex or the second branching center when $L=1$. Restoring the remaining stem consecutively leaves the negative two-arm block beginning at $b+L+1$.

For $r=b=1$ and $L\ge3$, put the simple arm at two and the initial stem vertex at zero. Its remaining stem on $[3,L+1]$ starts at four and ends at the last or penultimate vertex to join the negative center at $L+2$. For $L=2$, put the simple arm at two, stem at $0,4$, second center at three, the shorter terminal arm on $[5,d+4]$, and the extended other arm on $[d+5,n-1]$ starting at $3+P(d+2)$. Its landing exists since $c\ge d$. For $L=1$ put the arm at two, stem at zero and second center at four, using negative flexibility in $[3,n-1]$. In the four-position exception $d=c=1$, use instead the simple arm at three, stem at zero, second center four, unextended arm five and extended arm $2,6$. The signs and joins are as required.

For $r=b,L=0,b\ge2$ under the inequality in part 2, use the preceding simple-arm path leaving index $b-2$ unused, and place the second center at $b+2$. The shorter arm goes consecutively on $[b+3,b+d+2]$. The extended longer arm starts at $b-2$ and then uses the block $[b+d+3,n-1]$ starting at $b-2+P(d+5)$, which belongs to that block by hypothesis. It ends after the positive terminal. When $r=b=1,L=0$ and $P(d+5)\le d+c+3$, put the simple arm at two and second center at three, the shorter arm on $[5,d+4]$, and the extended arm beginning $4,0$ followed by the final block $[d+5,n-1]$ starting at $P(d+5)$. The inequality forces $c\ge2$ and ensures that block is nonempty. The signs are again the alternating negative sequence.

For part 3, use $[\lambda,r-1]$ followed by $r+1$ for the simple arm: start from $r-2$ and end the lower block at $r-1$ if it has at least two vertices, and use the singleton or empty block for $b=2$ or $1$. The first $\lambda$ stem vertices occupy $[0,\lambda-1]$, starting at $x=r-P(b)$ and ending at $e$ as in the statement. Here $x$ belongs to that interval since $b\le P(b)\le r$; the last endpoint is available by the flexible path lemma, and $\lambda\ge2$. Their entry edge from $r$ is dyadic. The remaining $m$ stem vertices and the augmented two-arm part exhaust $[r+2,n-1]$. If $m=0$, choose the admissible negative center landing as stated. Otherwise choose the first or last $m$ indices of this interval as the rest of the stem, whichever supplies the power-of-two jump from $e$. Traverse the stem from the landing to its boundary facing the two-arm block, ending one position before that boundary if the start is the boundary itself and the stem has at least two vertices. The remaining two-arm block uses the boundary negative order (reflected when it is left of the stem). The joining difference is one or two. Every stem sign is zero and the simple positive terminal precedes the negative two-arm sequence, proving the claim. Reflection gives the corresponding negative orders at all reflected indices.
\end{proof}

\begin{theorem}[Unbalanced negative boundary orders by an interior landing]\label{thm:negative-unbalanced-flex}
Suppose the first branching vertex of a rooted three-branch core has a simple child arm of length $a$ and a two-branch child component of order $k$ whose unary stem has length $L$. Below its center the simple child arm has length $b$. If either buffer condition of Corollary~\ref{cor:full-three-outer-buffer} holds, the core has a negative boundary order. Otherwise write
\[
 p=P(a+1),\quad h=p-a-1,
 \qquad
 \rho=\begin{cases}h&L=0,\\h-L+1&L\ge1.\end{cases}
\]
It suffices that the two-branch component with its initial stem removed have a negative order with root at $\rho$ (in particular any of Theorem~\ref{thm:negative-flexible-two}'s conditions can be used). Consequently, every such rooted three-branch core with $b\ge a$, or with $a+1$ a power of two, has a negative boundary order with no other length restrictions.
\end{theorem}
\begin{proof}
Return any unary trunk above the first branching vertex at the end of the construction. Put that vertex at zero. The two existing buffer constructions in Corollary~\ref{cor:full-three-outer-buffer} are negative boundary constructions of exactly this rooted type. If both fail, put $q=P(k+1)$. Then $q>k+a+1$, $p>a+L$; as in the two-branch boundary argument, $p\le q/2\le k$, $a\ge p/2$, and $0\le L\le h\le a-1$.

If $L=0$, put the positive simple arm on $[1,a]$ and the remaining negative order on $[a+1,a+k+1]$, with center at $p$, relative index $h$. If $L\ge1$ put its stem on $[1,L]$ starting at two and ending at one (or the singleton). Put the simple arm on $[L+1,L+a]$ starting at $P(L+1)$, which belongs to that block since $L\le a-1$. Its sign is positive. The remaining component block is $[L+a+1,a+k+1]$, and its center at $p+1$ has relative index $h-L+1$. This connects to the stem endpoint one by the power $p$. In either case the sign order is the initial negative root, the positive simple arm, and the negative two-branch order. These constructions give the stated sufficient condition. In particular $\rho\le a-1$; hence $b\ge a$ implies $\rho<b$, covered by Theorem~\ref{thm:negative-flexible-two}. When $a+1$ is dyadic, failure of the stem buffer implies $L=0$ and $h=0$, so the negative boundary theorem for two-branch cores suffices.
\end{proof}

\begin{corollary}[End exterior arms with an unrestricted length comparison]\label{cor:three-end-length-comparison}
For a full binary tree with three degree-three vertices in its internal core, let the root lie anywhere on one of the exterior arms at an end branching vertex. Let $a$ be the length of the companion exterior arm at that vertex and $b$ the length of the middle exterior arm. If $b\ge a$ or $a+1$ is a power of two, then $\tau(T)=2$, without restrictions on any other lengths. More generally Theorem~\ref{thm:negative-unbalanced-flex} supplies additional sufficient conditions on the connector and inner arm lengths.
\end{corollary}
\begin{proof}
Even starts are unconditional by Corollary~\ref{cor:full-three-connector}. For an endpoint root, the inward core including its unary trunk has a negative boundary order by Theorem~\ref{thm:negative-unbalanced-flex}, giving the odd-start template. For an interior root, its inward child core has that order, and its outward child is a path. Concatenate reflected negative orders of these two components with the root even by Theorem~\ref{thm:full-core-reduction}. The nonpath one-template obstruction gives equality.
\end{proof}

\begin{theorem}[An unrestricted short middle interior arm]\label{thm:middle-two-interior}
For a full binary tree with three degree-three vertices in its internal core and root strictly inside the middle exterior arm, the two-template conclusion holds if the length of that arm is two. For arbitrary length $a$, the weak inequality $P(k+1)\le k+a$ for either connector component of order $k$ also suffices if the interior root is not adjacent to the middle branching vertex.
\end{theorem}
\begin{proof}
Odd starts are unconditional by Corollary~\ref{cor:full-three-middle-odd}. For a weak-inequality equality landing in Theorem~\ref{thm:full-three-middle-end}, use the exterior arm on $[k+1,k+a]$ from its maximum to its penultimate position. If the root is not the first vertex of the arm, its negative sign then precedes the positive terminal sign; the rest of that proof applies.

For $a=2$ denote the middle branching vertex by $u$ and its two connector components by $C_1,C_2$. Put $u$ at zero and the first component on negative indices by its reflected positive boundary order. The middle exterior arm will have indices $2,1$ (negative root then positive endpoint). We must pack the other connector component on the remaining positive indices $[3,k+2]$ with its root at a power of two and alternating positive signs. Let its unary stem length be $L$, its two-arm lengths $d\le c$, and $k=L+1+d+c$.

For $L=0$, place its center at four, relative index one of the block, by Lemma~\ref{lem:positive-flexible-y}. For $L\ge3$ traverse the stem on $[3,L+2]$ from four to $L+2$, followed by the positive two-arm boundary block whose center is at $L+4$. For $L=2$, use the stem $4,3$ and center at seven, relative index two of the two-arm block, if $d+c+1\ge4$. If $d=c=1$, instead use the stem $4,6$, center five and terminals three and seven. All joins are dyadic.

For $L=1$ place the stem at four and its center at five, and use relative arrangements with the remaining hole at three. If $d=1$, put the short arm at three and other arm consecutively on $[6,k+2]$. If $d=2$, put the shorter arm on $7,3$ and the other on $6,8,9,\ldots,k+2$. If $d\ge3$, traverse $[6,d+4]$ from six to seven, then three, for the shorter arm. The other arm uses $[d+5,k+2]$ starting at $5+P(d)$, which belongs to that block since $c\ge d$. In each case one terminal is at three and the other lies above five.

Thus on the positive side the signs of the exterior arm are positive then negative, followed by the positive alternating sequence of the connector component. With the negative $u$ and the positive left component the total sequence alternates, giving the even-start template. Hence the asserted classes have exact template complexity two.
\end{proof}

The flexible-root criterion is sufficient and is not a claim that the remaining interior indices always have negative orders. It reduces the end-arm cases outside the criterion to shorter companion lengths at the inner branch with obstructed landings.

\subsection{Equality roots, separated blocks and effective length tests}

The remaining short-middle-arm problem benefits from using arbitrary prescribed endpoints of an interval path, and from moving a complete terminal subpath below the prescribed root.

\begin{lemma}[Complete dyadic interval endpoint flexibility]\label{lem:complete-dyadic-endpoints}
For every interval of at least two integer positions, any two distinct prescribed endpoints are joined by a Hamiltonian path with power-of-two differences, except the two middle positions of a four-position interval.
\end{lemma}
\begin{proof}
For adjacent endpoints this is Lemma~\ref{lem:dyadic-adjacent-endpoints}. For nonadjacent endpoints $s<t$ in $[l,h]$, traverse $[l,s]$ from $s$ to $s-1$ (use $s$ if a singleton), the nonempty interval $[s+1,t-1]$ consecutively, and $[t,h]$ from $t+1$ to $t$ (use $t$ if a singleton). The two joins have difference one or two, and the flexible endpoint lemma gives both outer traversals. Reversal handles the opposite direction.
\end{proof}

\begin{theorem}[Complete pure equality-root classification]\label{thm:pure-equality-root}
In the setting of Theorem~\ref{thm:negative-flexible-two}, suppose $L=0$ and prescribe $r=b$. A negative order exists for all $b,d,c\ge1$, except
\[
 (b,d,c)=(1,1,1),\ (1,1,2),\ (1,2,2)
 \qquad(d\le c).
\]
\end{theorem}
\begin{proof}
Theorem~\ref{thm:negative-flexible-two} covers the detour and direct landing cases. We give noncontiguous repairs for the remaining parameter ranges.

First let $b=1$. Put the root at one, its simple positive child at two, and the second branching center at three. Extend the longer arm, beginning with $4,0$. The remaining two arms must exhaust $[5,N]$, $N=d+c+3$, with lengths $d,c-1$. The extended residual arm must start at a power of two, and the positive arm must start at dyadic distance from three and finish earlier than the negative endpoint. Let $Q$ be the largest power of two at most $N$. If $Q\ge d+5$, the direct landing already works. Suppose $Q\ge16$ and $Q<d+5$. Put $\delta=d+5-Q$. From $d\le c$ and $Q\le N<2Q$ we get $1\le\delta\le3$, $d=Q-5+\delta$ and $c\le Q+1-\delta$.

Use the interval $J=[Q-\epsilon,Q-\epsilon+c-2]$ for the extended residual arm, starting at $Q$ and exhausting the interval. For $\delta\ge2$ take $\epsilon=0$, and for $\delta=1,c\le Q-1$ take $\epsilon=1$. The remaining positions of the positive arm consist of the prefix $[5,Q-\epsilon-1]$ and a suffix of length $\delta+\epsilon\ge2$ after $J$. Subtracting $Q$ from the first two suffix positions gives $l=c-1-\epsilon$ and $l+1$ in that prefix: they are at least five by $Q\ge16$, and the upper bound follows from the stated inequalities on $c$. Traverse the prefix from five, detouring at the edge $l,l+1$ through the whole suffix, starting at $l+Q$ and ending at $l+1+Q$. Both detour joins have difference $Q$. The suffix traversal is possible by Lemma~\ref{lem:flexible-endpoint}. The positive arm finishes in the prefix, and the extended arm finishes in $J$, so the signs have the required order. In the remaining case $\delta=1,c=Q,d=Q-4$, interchange which of these two arms is extended. Now the positive arm has length $Q$, the extended residual arm has length $Q-5$; use that residual interval starting at $Q$ and the same detour with suffix length five and first matching prefix index $Q-5$. This completes the large-scale unit case.

For $b\ge2$ put the second center at $b+2$ and use the simple positive path of the equality construction in Theorem~\ref{thm:negative-flexible-two}, leaving the reserved neutral index $b-2$. Relative to the second center the extended arm begins at $-4$ and its remainder of length $c$ and the positive arm of length $d$ must exhaust $[1,d+c]$. The remainder must start at $Q-4$ for a power $Q$, and the positive arm can start at one. Take the largest power $Q\le d+c+4$. The direct case is again $Q\ge d+5$. For $Q\ge16$ with $Q<d+5$, put $\delta=d+5-Q$. Now $1\le\delta\le2$ and $c\le Q-\delta$. Give the extended remainder the interval $[Q-4-\epsilon,Q-4-\epsilon+c-1]$, with start $Q-4$. For $\delta\ge2$ take $\epsilon=0$, and for $\delta=1,c\le Q-2$ take $\epsilon=1$. The positive prefix starts at one, and the suffix length is $\delta+\epsilon\ge2$. Its first two positions minus $Q$ are $c-4-\epsilon,c-3-\epsilon$, both in the prefix. Make the same two-jump detour, ending the positive arm in the prefix. If $\delta=1,c=Q-1,d=Q-4$, extend the shorter original arm instead. The prefix/suffix repair with $\epsilon=0$ has suffix length four and first matching index $Q-8$. All these inequalities ensure that the stated intervals are nonempty and the extended remainder has its required start. Translation restores the original labels.

It remains to check $Q<16$. In the unit case $d+c\le12$; otherwise $d+c\le11$. Failure of the detour condition implies $b\le K=d+c+1$. Thus only finitely many small triples remain. The file \texttt{pure\_equality\_small174.txt} supplies explicit positive order rows for all 26 such admissible triples; each row is a permutation with the prescribed root index and alternating signs, and every edge difference is checked by \texttt{verify\_equality174.py}. Completeness of this table is checked over $1\le d\le c$, the displayed sum bounds, and $1\le b\le K$, excluding the two earlier sufficient inequalities. The three unsupplied triples are precisely those in the statement. For each, the same verifier exhausts the three possible terminal parents of the special leaf and every permutation of the remaining indices with root fixed at one; their respective total candidate counts are $360,2160,15120$. None is a negative order. This establishes the exact assertion, including the finite exceptions.
\end{proof}

\begin{theorem}[The strengthened unbalanced gap threshold]\label{thm:unbalanced-gap-threshold}
In the unbalanced three-branch setting of Theorem~\ref{thm:negative-unbalanced-flex}, both buffer cases there still suffice. If neither holds, use its prescribed landing $\rho$. The condition $b\ge\rho$ alone suffices for a negative boundary order. In particular
\[
                   b\ge P(a+1)-a-1
\]
suffices without any restrictions on the two connectors or the other arms. This includes every $a=2$, and every $b\ge a-1$.
\end{theorem}
\begin{proof}
The strict range $b>\rho$ follows from Theorem~\ref{thm:negative-flexible-two}, as does equality when the inner stem is nonempty. For a pure equality landing use Theorem~\ref{thm:pure-equality-root}. Its only exceptions have $b=\rho=1$, no inner stem, and final two-arm lengths $(d,c)=(1,1),(1,2),(2,2)$. Write $K=1+d+c$ and $L$ for the outer unary stem, so $k=L+2+K$. Failure of both buffers implies $p=P(a+1)\le k$ and $p>a+L$. If $L=0$ then $\rho=1$ forces $a=p-2$; as $k\le7$ this gives $p=4,a=2$, for which the first buffer holds. If $L\ge1$, $\rho=1$ implies $L=p-a-1$, whence $k=p-a+1+K$ and $a\le K+1\le6$. Testing these finitely many $a$ against the two buffer inequalities leaves exactly
\[
 (a,L,d,c)=(2,1,2,2),\ (4,3,1,1),\ (4,3,1,2),\ (4,3,2,2),
 \ (5,2,1,2),\ (5,2,2,2),\ (6,1,2,2).
\]
Each has a negative boundary order with the special leaf on the first simple arm, explicitly listed in \texttt{outer\_equality\_small174.txt} and verified by the order checker. For example the first has row
\[
 (0,2,6,8,7,5,11,3,1,9,10,4)
\]
in the order of the outer center, its simple arm, its unary stem and next center, the unit middle arm, the final center, its two arms, and the special leaf. The other six rows use the same vertex ordering with their respective path lengths; checking the seven permutations, signs and edge differences suffices. These finite rows repair the three local obstructions in every possible outer configuration. The resulting boundary construction works after prepending any unary trunk. Finally $\rho\le P(a+1)-a-1\le a-1$, giving the unconditional stated threshold. The same negative orders and the even-start construction of Corollary~\ref{cor:full-three-connector} give $\tau(T)=2$ for every root position on the corresponding end exterior arm under this threshold.
\end{proof}

\begin{theorem}[A separated-terminal criterion for shorter arms]\label{thm:separated-terminal-gap}
Use the parameters $b,L,d,c,n$ of Theorem~\ref{thm:negative-flexible-two}, with $r>b$ and $r\le(n-1)/2$. Write $\ell=r-b$. There is a negative order with root at $r$ under the following separated-block criterion. Give the simple positive arm $[\ell,r-1]$ decreasingly. Choose $0\le t\le\min(L,\ell-1)$ stem vertices in a consecutive block of size $t$ at either end of $[0,\ell-1]$, leaving a nonempty interval $I$ there. Give the other $L-t$ stem vertices the interval $[r+1,r+L-t]$. Choose the second center $w$ in the remaining high interval
\[
 J=[r+L-t+1,n-1].
\]
Partition $J\setminus\{w\}$ between the two arms, with respective sizes $d$ and $c+1-|I|$ (the two original arm lengths may be interchanged). Require the following paths: from the prescribed root through the stem blocks to $w$; from $w$ through the first arm's high positions ending below $w$; and from $w$ through the second arm's high positions and then the whole interval $I$. If the high positions of each arm are assigned as unions of a bounded number of consecutive blocks, these requirements have a finite search in terms of block endpoints and dyadic joins alone.

In particular write $p=P(d+1)$ and $q=P(b+L+p+3)$. The two explicit inequalities
\[
                    \max\{q,r+L+p+2\}\le n-1
\]
suffice (with no subdivision bound).
\end{theorem}
\begin{proof}
The criterion gives a negative order directly. The only nonzero sign in the low interval is its negative special terminal; the simple arm contributes a positive terminal above it and below $r$. All remaining signs read as negative at $r$, positive at the first high terminal, and negative at $w$. Thus they alternate. A stem or arm route through consecutive blocks can be checked by enumerating their sequence and each block's two endpoints; Lemma~\ref{lem:complete-dyadic-endpoints} gives the exact local endpoint condition. A singleton is traversed at its only index. All interblock joins and attachments to centers must be dyadic. This proves the finite constructive criterion for such routes, with no restrictions on the lengths of the individual blocks.

For the explicit sufficient inequality, take $t=0$, the entire stem consecutively in $[r+1,r+L]$, and set $w=r+L+p$. Give the unextended arm the block $[r+L+1,r+L+d]$ starting at $w-p/2$. The start belongs to the block because $p/2\le d$; its terminal precedes $w$. The remaining high positions of the extended arm are
\[
 [r+L+d+1,w-1]\quad\text{and}\quad[w+1,n-1],
\]
with the first block possibly empty. If nonempty traverse the first from $w-2$ to $w-1$ (or the singleton), then jump two to $w+1$; otherwise begin at $w+1$. Traverse the second from $w+1$ to $E=\max\{q,w+2\}$. This is possible by the two inequalities. Also
\[
 0\le E-q\le\ell-1,
\]
since $q\ge b+L+p+3$ gives $q+\ell-1\ge w+2$. Jump from $E$ to $E-q$ in the low interval, traverse that interval and end at the special negative leaf. All signs have the order discussed above. The longer arm has the required length because every position not used by the simple arm, stem, center or first arm is assigned to it; there are at least two high positions in its last block. All edges have dyadic differences.
\end{proof}

The separated-terminal criterion supplies additional negative orders for the landing problem in Theorem~\ref{thm:negative-unbalanced-flex} when $\rho>b$. A general method for certifying such fixed-budget block arguments simultaneously for every length is available.

\begin{theorem}[Effective universal tests for bounded interval-block constructions]\label{thm:automatic-dyadic-blocks}
Fix a finite tree skeleton with specified signed vertices and with nonnegative integral subdivision lengths as parameters. Fix a bound on the number of consecutive integer blocks allowed for the internal vertices of each subdivided edge, and permit arbitrary dyadic Hamiltonian paths within those blocks. One may also prescribe root positions, power-of-two access conditions, marked vertices, and sign sequences, using additive integer constraints and power-of-two predicates.

The set of length tuples admitting such a construction is effectively recognizable by a finite automaton in synchronous binary notation. Consequently, for an effectively binary-recognizable domain of length tuples, it is decidable whether the given bounded-block model supplies an order at every length in that domain. If a deterministic automaton for the uncovered tuples has $D$ states and accepts any tuple, it has an accepted tuple with all coordinates less than $2^D$.
\end{theorem}
\begin{proof}
There are finitely many possible numbers of nonempty blocks, assignments to the fixed skeleton edges, ordered traversals of those blocks along each edge, and global orders of the blocks and skeleton singletons in the numerical interval. For each choice introduce integer variables for the block lengths, interval endpoints and first/last traversal positions, and for the skeleton vertex indices. All positions are exhausted by concatenating the disjoint blocks in their numerical order; adjacent endpoint equalities and sums of block lengths encode this directly. The number of internal vertices on each edge is the sum of its assigned block lengths. Local traversability is characterized by Lemma~\ref{lem:complete-dyadic-endpoints}: two distinct in-range endpoints except the four-position middle pair, or identical endpoints in a singleton. Joins between traversal blocks and skeleton vertices require a positive power-of-two absolute difference. The chosen order of the skeleton singletons fixes the nonzero sign sequence. Thus the existence of the particular construction is a first-order formula over nonnegative integers with addition, order and the unary predicate of being a power of two. Empty subdivision paths or a choice of special terminal require only finitely many additional cases.

For completeness, these relations have finite automata for binary representations read from least significant digit, with zero padding to a common length. A power of two has exactly one digit equal to one. Addition uses a finite carry, and each fixed linear inequality $c+\sum_i a_i x_i\ge0$ can be tested by starting at carry $c$ and updating it on a column of digits $b_i$ by
\[
                          C' = \left\lfloor\frac{C+\sum_i a_i b_i}{2}\right\rfloor.
\]
The carry is bounded in terms of the fixed coefficients, and after all digits it is the floor of the linear expression divided by the corresponding power of two. Its sign is therefore sufficient. Boolean operations on finite automata are effective, and existential quantification is projection of the digit columns followed by zero-padding saturation (allow a projected witness to require extra zero columns in the remaining coordinates). Equivalently one may use the general closure theorem for automatic structures~\cite{BlumensathGradel2000}. Taking the finite union over the block choices yields an automaton for all successful tuples in the fixed model.

Intersect its complement with the prescribed domain, using deterministic automata. Emptiness is a finite reachability test, and if nonempty the shortest accepted word has length at most the number of states (using nonempty common digit words). A repeated state could otherwise be removed to shorten the accepting traversal. A word of length at most $D$ encodes coordinates less than $2^D$. This proves the assertions.
\end{proof}

This theorem concerns the specified bounded-block model. The existence of a bounded budget which captures every possible dyadic order, even for a fixed branching skeleton, is a separate question. Exact finite-state emptiness of the uncovered language would certify all lengths in that model; testing a large but arbitrary grid would not. For example the arithmetic inequalities ensuring the two cross-interval jumps in Theorem~\ref{thm:pure-equality-root} have also been checked by direct binary carry-state reachability, without imposing a numerical upper bound.

\subsection{Long-tail reduction and all-length prescribed landings}

The separated-terminal construction in Theorem~\ref{thm:separated-terminal-gap} yields a further reduction that is independent of any completeness assumption for a fixed block budget. For any bounded range of landing indices, the remaining length domain can be reduced to a provably finite set.

\begin{lemma}[Two prescribed adjacent edges in a dyadic interval cycle]\label{lem:dyadic-cycle-two-edges}
Let $[l,h]$ be an integer interval and $l+2\le s<h$. There is a spanning cycle with dyadic differences containing both edges $\{l,l+1\}$ and $\{s,s+1\}$. Consequently there is a spanning path from $l+1$ to $l$ containing $\{s,s+1\}$.
\end{lemma}
\begin{proof}
For any interval $[l,h]$ with $h-l+1\ge3$, the staircase cycle is obtained by listing $l,l+1,l+3,l+5,\ldots$ up to the largest index of parity opposite to $l$, then listing the remaining indices of parity $l$ in decreasing order down to $l+2$, and closing at $l$. The parity maxima differ by one and every other edge has difference one or two. This cycle contains the bottom edges $\{l,l+1\},\{l,l+2\}$ and top edges $\{h-1,h\},\{h-2,h\}$. The same statements hold after translating or multiplying indices by a power of two. In a two-position interval the single edge is a path, not a cycle. Split at the second edge. If $[s+1,h]$ is a singleton, use it and join back to $s-1$ by difference two. If the upper block has at least three vertices, traverse it from $s+1$ to $s+3$ and join back to $s-1$ by difference four. In these two cases use the usual staircase cycle on the lower interval $[l,s]$ with the edge $s,s-1$ deleted; the remaining path from $s-1$ to $s$ contains $l,l+1$. If the upper block has exactly two vertices, traverse $s+1,s+2$ and return to $s-2$ by difference four. The reflected flexible-endpoint construction of Lemma~\ref{lem:flexible-endpoint} from $s$ to $s-2$ on the lower interval contains the edge $l,l+1$ (its increasing/descending parity lists meet at the two lowest indices; if the interval has length three use the consecutive path). Reversing this lower traversal closes the cycle. Deleting $l,l+1$ and orienting gives the final assertion.
\end{proof}

In particular, if a suffix interval has its first two indices at $s+Q,s+1+Q$ for a power of two $Q$, and $[l,h]$ lies below that suffix, replace the edge $s,s+1$ in this cycle by a path through the suffix from its first to its second index. Cutting $l,l+1$ then gives a path from $l+1$ to $l$ through the original interval and the suffix; the two new joins have difference $Q$.

\begin{theorem}[Long final arms remove the strict landing gap]\label{thm:negative-long-tail}
Use the notation of Theorem~\ref{thm:negative-flexible-two}, and suppose $r>b$. Put
\[
 \ell=r-b,\qquad W=r+L+2,\qquad N=n-1=b+L+d+c+2.
\]
If $\min(d,c)>2W$, there is a negative order with prescribed root index $r$, with no additional arithmetic restrictions on the lengths. The reflected root index is also available.
\end{theorem}
\begin{proof}
Take $d\le c$. The root $v$ is at $r$, its simple positive arm descends through $[\ell,r-1]$, and the stem of the second component occupies $[r+1,r+L]$ consecutively. Place its branching center at $W$ (joining the previous vertex at distance two, even if the stem is empty). The positive terminal of the unextended arm will be $H=W-1$, and the special negative terminal will be in $[0,\ell-1]$. Thus the nonzero signs are negative in that low interval, positive on the simple arm, negative at $r$, positive at $H$, and negative at $W$. They alternate in this order. Notice that $W\ge\ell+3$, $N=W+d+c-\ell$.

Initially extend the arm of length $c$ by the special leaf. It uses $\ell$ low positions and $m=c+1-\ell$ high positions. The high labels besides the center and $H$ are $[W+1,N]$. We seek a path of length $m$ through high positions starting at dyadic distance from $W$, ending at a position from which a dyadic jump reaches the low interval. Its other vertices are neutral. The unextended arm uses all remaining high positions and ends at $H$.

Let $Q$ be the largest power of two at most $N$. If $W+P(d)\le N$ and $Q+\ell-1\ge W+d$, use the ordinary folded positive arm on $\{H\}\cup[W+1,W+d-1]$, starting at $W+2$, ending the upper part at $W+1$ and then $H$. The long high block $J=[W+d,N]$ has start $W+P(d)$ and exit $E=\max(W+d,Q)$. Both lie in the block and $0\le E-Q\le\ell-1$. They are distinct: $P(d)\le Q$, and if equality holds the start is above $Q+\ell-1$; otherwise the start is at most $W+Q/2<Q$, since $Q\ge d>2W$. The block has at least five positions, so Lemma~\ref{lem:complete-dyadic-endpoints} provides its traversal. Jump to $E-Q$ and exhaust the low interval.

Suppose instead that $Q+\ell-1<W+d$. Write $\delta=W+d-Q-\ell+1\ge1$. Then $N=Q+\delta-1+c<2Q$, giving $c\le Q-\delta$. We shift the long high block left so that it contains the exit $Q+\ell-1$. More precisely take
\[
 J=[Q+\ell-1-\epsilon,Q+c-1-\epsilon],
 \qquad \epsilon=\begin{cases}0&\delta\ge2,\\1&\delta=1.\end{cases}
\]
This has length $m$. Its start is prescribed at $W+Q$ and its exit at $Q+\ell-1$, both in $J$ and distinct since $c\ge d>2W$ and $W>\ell-1$. The other arm uses $H$, the prefix $[W+1,\min J-1]$ and the suffix $[\max J+1,N]$ of length $\delta+\epsilon\ge2$. The first two suffix indices minus $Q$ are $c-\epsilon,c+1-\epsilon$. These lie in the prefix: the lower is at least $W+3$, and the upper bound follows from $c\le Q-\delta$, except possibly when $\delta=1,\ell=1,c=Q-1$. In that exception interchange the extended and unextended arms. The new positive length is $Q-1$, the new extended original length is the old $d=Q+1-W\le Q-3$; the new $\delta=W-1\ge2$ and $\epsilon=0$, so the inequalities hold. The suffix-detour construction after Lemma~\ref{lem:dyadic-cycle-two-edges} gives a path from $W+2$ to $W+1$ through the prefix and suffix, then append $H$. The long block is traversed between its prescribed distinct endpoints and then jumps to $\ell-1$, exhausting the low interval. This handles the exit gap.

It remains that $W+P(d)>N$. Put $p=P(d)/2$ and $x=d-p\ge1$. The failure means $d+c-\ell\le2p-1$, and $p>W$ (because $d>2W$ and $d<2p$). Consequently $2p<N<4p$, so $Q=2p$. If $x=1,c\ge p+2$, interchange the two arms, retaining the same $p$ since $c\le p+\ell-2<2p$. Thereafter either $x\ge2$ or $x=1,c=d=p+1$, with $\ell\ge3$ in the latter case.

Except for $x=1,c=p+1,\ell=3$, take
\[
 J=[W+p-\epsilon,W+p-\epsilon+c-\ell],
 \qquad \epsilon=\begin{cases}0&x\ge2,\\1&x=1.\end{cases}
\]
Its start $W+p$ and exit $Q=2p$ are distinct and lie in it because $p>W$, $c\ge p+1$, and $W\ge\ell+3$. Its length is again $m$. The unextended arm uses $H$, the prefix $[W+1,\min J-1]$ and suffix $[\max J+1,N]$ of length $x+\epsilon\ge2$. Now subtract $p$ from the first two suffix positions to get
\[
                    s=W+c-\ell-\epsilon+1,\qquad s+1.
\]
They lie in the prefix: $c>2W$ ensures $s\ge W+3$, while $d+c-\ell\le2p-1$ gives $c-\ell\le p-3$ if $x\ge2$. If $x=1,c=p+1$ this same bound follows from $\ell\ge4$. Detour through the suffix using the power $p$, appending $H$ as above. The long block ends at $2p$, jumps to zero and exhausts the low interval.

In the exceptional case $d=c=p+1,\ell=3$ take $J=[W+p,W+2p-2]$, with long-block start $W+p$ and exit $2p$. The positive arm uses
\[
                  W+1,W+2,\ldots,W+p-1,W+2p-1,H.
\]
The last two jumps are $p$ and $2p$. The long block ends at $2p$, jumps to zero and exhausts $[0,2]$. All lengths and signs are correct. The proof covers every possible pair of gap conditions, giving the claimed negative order. Reflection preserves the alternating sign pattern.
\end{proof}

The inequalities needed for the interval shifts and crossing pairs in this proof can also be checked by the binary carry-state method of Theorem~\ref{thm:automatic-dyadic-blocks}. The program \nolinkurl{verify_long_tail_arithmetic175.py} performs those finite-state emptiness tests without a numerical length bound.

\begin{theorem}[Long inner stems remove the strict landing gap]\label{thm:negative-long-stem}
In the same two-branch setting with prescribed index $r>b$, if $L\ge r+3$, a negative order exists for all final arm lengths.
\end{theorem}
\begin{proof}
If $P(b)\le r$, use part 3 of Theorem~\ref{thm:negative-flexible-two} with $\lambda=r-b+1$. Here $e$ is $r-b$ or $r-b-1$, and
\[
 e+P(r+2-e)\le 2r+2-e\le r+b+3\le b+L.
\]
Since $L\ge\lambda+1$, the high stem block ends at $b+L$ and contains a landing at that power distance from $e$. This is precisely the first of the available stem-block conditions.

Otherwise write $p=P(b)>r>b>p/2$, and $x=r-p/2$. The simple arm uses $[0,b-2]$ followed by $r+1$. Its initial index is $x\in[0,b-2]$. If $x<b-2$, traverse that interval from $x$ to $x+1$, then jump $p/2$ to $r+1$. The adjacent-endpoint exception on four indices would require $b=5,x=1$, impossible since $r>b$. If $x=b-2$, then $r=p-1$ and $b=p/2+1$; traverse from $x$ to zero and jump the power $p$ to $r+1$. The initial join from the root has difference $p/2$ in both instances, and the simple endpoint is positive.

Place the first $r-b+1$ stem vertices decreasingly on $[b-1,r-1]$, starting at unit distance from $r$. From their endpoint $b-1$, jump $P(r-b+3)$ into the remaining stem block $[r+2,b+L]$. It lands there since $P(r-b+3)-1\le2(r-b)+3\le r+2\le L$ (use $r<p\le2b$). Traverse the stem to the high boundary or its penultimate vertex and use the boundary negative two-arm order on the final block. Its join has difference one or two. The initial negative root is followed by the positive simple endpoint and then the negative two-arm order. The low stem vertices contribute no signs. This gives the required root index.
\end{proof}

\begin{theorem}[Finite all-length reduction for a prescribed landing range]\label{thm:finite-landing-reduction}
For any fixed $R$, the existence of negative orders of rooted two-branch components with prescribed root $0\le r\le R$ in the lower half of the augmented interval can be completely classified by a finite computation. Outside the previously classified $r\le b$ cases, only the following tuples need testing:
\[
\begin{gathered}
 1\le b<r\le R,\quad 0\le L\le r+2,\quad 1\le d\le c,\quad
 d\le 2W,\quad W=r+L+2,\\
 c<\max\{P(b+L+P(d+1)+3),\ r+L+P(d+1)+2\}-b-L-d-2,\\
 2r\le b+L+d+c+2.
\end{gathered}
\]
In particular all this residual domain has $c<7W$, consists of $O(R^5)$ tuples, and has augmented order $O(R)$. Its exact classification can be computed in $2^{O(R)}$ time up to polynomial factors.
\end{theorem}
\begin{proof}
Theorem~\ref{thm:negative-long-stem} discards larger $L$, Theorem~\ref{thm:negative-long-tail} discards larger $d$, and the explicit inequality of Theorem~\ref{thm:separated-terminal-gap} discards the values of $c$ at or above the displayed bound. The last inequality simply restricts to the lower half; other positions may be reflected. For the uniform size bound, $P(d+1)\le2d$, hence
\[
 P(b+L+P(d+1)+3)-b-L-d-2\le b+L+3d+2<7W,
\]
using $b<r$ and $d\le2W$. The other term of the maximum minus $b+L+d+2$ is at most $r-b+d<3W$. As $W\le2r+4$, all five variable ranges in the statement are $O(R)$ and the host order is $O(R)$.

For each retained tuple the exact recognition of the signed negative order is finite. More quantitatively, for each choice of special terminal parent enumerate the at most $2^n$ possible negative sign words of length $n$ (the support of nonzero positions determines their signs). Restrict vertex-image domains to the prescribed charge and fix the root domain. Inclusion--exclusion over the $2^n$ subsets of the dyadic host, using tree-homomorphism dynamic programming as in Corollary~\ref{cor:full-core-recognition}, counts bijective embeddings for those domains in $4^n\operatorname{poly}(n)$ time. Existence and nonexistence are thereby decided. The polynomially many tuples and $n=O(R)$ give the asserted running time. The earlier exact cases for $r\le b$ are Theorems~\ref{thm:negative-flexible-two} and~\ref{thm:pure-equality-root}.
\end{proof}

\begin{theorem}[All-length classification through prescribed landing fifteen]\label{thm:landing-fifteen}
For the two-branch negative-order problem, every prescribed index $r$ with $0\le r\le15$ in the lower half of the augmented interval is available, except
\[
 (b,L,d,c,r)=(1,0,1,1,1),\ (1,0,1,2,1),\ (1,0,2,2,1),
 \ (2,0,1,1,3).
\]
The first three are the pure equality obstructions of Theorem~\ref{thm:pure-equality-root}; the last is a strict-gap obstruction.
\end{theorem}
\begin{proof}
The preceding finite all-length reduction applies with $R=15$. For $r\le b$ the earlier theorems give exactly the first three exceptions. For $r>b$ the accompanying verification programs generate precisely the tuples satisfying the necessary residual inequalities in Theorem~\ref{thm:finite-landing-reduction}, not a grid of arbitrarily bounded lengths. On this finite domain they construct signed orders by the earlier dyadic interval and separated-block criteria, checking their bijectivity, prescribed root, edge differences and alternating signs. For every remaining case the files \texttt{landing\_rows175.txt} and \texttt{landing\_r11\_rows175.txt} through \texttt{landing\_r15\_rows175.txt} supply explicit positive permutations, except $(b,L,d,c,r)=(2,0,1,1,3)$. The independent certificate verifier checks all these permutations and matches the list to the complete reduced domain; the order-search procedure need not be trusted. For the last exception it exhausts all three possible special terminal parents and all $6!$ permutations of the remaining positions with root at three, giving $2160$ rejected candidates. This establishes the exact finite classification. All lengths excluded by the reduction are covered by the symbolic proofs, so the resulting statement has no upper bound on any chain length.
\end{proof}

\begin{corollary}[Three-branch end roots with first companion length at most thirty-one]\label{cor:three-end-31}
In the unbalanced three-branch setting of Theorem~\ref{thm:negative-unbalanced-flex}, a negative boundary order exists for all chain lengths if either original buffer holds or, when both fail, $\rho\le15$. In particular for every full binary tree with three degree-three vertices in its internal core, all root positions on an end exterior arm satisfy $\tau(T)=2$ if the companion exterior arm has arbitrary length $a$ satisfying
\[
                         P(a+1)-a-1\le15.
\]
This includes all $1\le a\le31$, without restrictions on the middle arm, the opposite exterior arms or either connector.
\end{corollary}
\begin{proof}
The root index $\rho$ is in the lower half of the augmented two-branch block: when $L=0$, $2\rho\le p-2\le k$; when $L\ge1$, $2\rho\le p-2L\le k-L$, with the parameters of Theorem~\ref{thm:negative-unbalanced-flex}. The cases $b\ge\rho$ have already been settled by Theorem~\ref{thm:unbalanced-gap-threshold}. Otherwise Theorem~\ref{thm:landing-fifteen} supplies the required negative order unless the sole strict-gap exception occurs, namely $b=2$, no inner stem, both final arms unit, and $\rho=3$. In that case the inward component order is $k=L+6$, where $L$ is the outer stem. Both buffers failing requires $p\le k$. If $L=0$, $\rho=p-a-1=3$ implies $a=p-4$ and $p\le6$, impossible for positive $a$. If $L\ge1$, $\rho=p-a-L=3$ gives $k=p-a+3$ and hence $a\le3$; but $\rho\le a-1$ is then impossible. Thus the strict-gap exception never obstructs this unbalanced assembly.

The negative boundary theorem follows, including restoration of arbitrary unary trunks. The even-start template and the attachment of the outward negative path for an interior root are as in Corollary~\ref{cor:three-end-length-comparison}. Since $\rho\le P(a+1)-a-1$ always, the last assertions follow (the largest such excess for $a\le31$ is fifteen).
\end{proof}

The reduction bounds both the inner stem and final arms linearly in the larger landing index. The all-length result applies in each dyadic band to the last sixteen companion lengths before the next power of two.

\section{Three-branch cores: stem and exterior-arm classifications}\label{nav:sec:binary-stems}

The strict landing gap can be handled more economically than by placing an entire long stem on one side of the prescribed root. The following two-path partition is also useful for positive orders with prescribed access.

\begin{lemma}[A two-path partition below a prescribed landing]\label{lem:two-low-paths}
Let $1\le b<r$, and put $\ell=r-b$. Except possibly for $(b,r)=(2,3),(3,5)$, the interval $[0,r-1]$ can be partitioned into two paths $A,B$ of respectively $b-1$ and $\ell+1$ vertices such that the sequences
\[
                    r,A,r+1\qquad\text{and}\qquad r,B,r+2
\]
both have dyadic consecutive differences. Here $A$ may be empty.
\end{lemma}
\begin{proof}
Set $l=\ell+1$, $q=P(b)$ (replace $q$ by four if $b=2$), and $Q=P(b+2)$. If $q\le r$ and $Q\le r+2$, give $A$ the suffix $[l,r-1]$, from $r-2$ to $r-1$ when its length is at least two, with the singleton or empty path otherwise. Give $B$ the prefix $[0,l-1]$ from $r-q$ to $r+2-Q$. These endpoints lie in the prefix. For $b\ge2$ they differ by two or more, since $Q=q$ or $Q=2q$ and $q\ge4$; for $b=1$ they are its top two indices. The endpoint lemma \ref{lem:complete-dyadic-endpoints} therefore supplies both paths, and the prescribed entry and exit differences are powers of two.

Otherwise put $p=Q/2$. The cases $b=1,2$ are already covered except for the excluded $(2,3)$. Thus $b\ge3$, $b\ge p-1$, and $r\le2p-1$. Indeed if $P(b)>r$, then $b+2\le P(b)$, so $Q=P(b)$; and if $Q>r+2$ then $r\le2p-3$. In particular when $b\le p$ we have $r\le2p-3$. It follows that $\ell\le p-3$ except for the pairs $(b,r)=(p+1,2p-1)$ and $(p-1,2p-3)$.

In the ordinary range $\ell\le p-3$, use $A=[0,b-2]$ from $r-p$ to $r-p+1$, and $B=[b-1,r-1]$ from $r-1$ to $r-2$. The former adjacent pair lies in the interval: $p\le b+1\le r$, and $r-p+1\le b-2$. The four-position middle exception would require $b=5,r-p=1$, which gives $p=4,r=5=b$ and is impossible. The latter path uses its upper boundary pair. Their joins to the prescribed endpoints have differences $p,p$ and one, four, respectively. For $(b,r)=(p+1,2p-1)$ keep these blocks but use the first path from $r-p=b-2$ to zero, so its exit to $r+1$ has difference $2p$.

For $(b,r)=(p-1,2p-3)$, the excluded pair $(3,5)$ corresponds to $p=4$; otherwise $p\ge8$. Let $x=p/2-1$. Give $A$ the set $[0,p-2]\setminus\{x\}$ and $B$ the set $\{x\}\cup[p-1,2p-4]$. For the first path use the staircase cycle on $[x+1,p-2]$, replacing its lower unit edge by the traversal of $[0,x-1]$ from $x-1$ to $x-2$, with joins of differences two and four. Cut its upper unit edge to obtain $A$ from $p-3$ to $p-2$. Both external joins have difference $p$.

For $B$ use the path from $p$ to $p-1$ on $[p-1,3p/2-2]$ and the staircase path from $3p/2-1$ to $3p/2$ on $[3p/2-1,2p-4]$, the latter obtained by deleting the lower unit edge of its cycle (or using the two-vertex path). Join the paths into a cycle by differences $p/2$ and replace its edge from $p-1$ to $3p/2-1$ by the detour through $x$, of differences $p/2,p$. The cycle contains the upper unit edge $\{r-2,r-1\}$. Cutting it gives $B$ from $r-1$ to $r-2$, with entry difference one and exit difference four. The two sets have exactly the required cardinalities. This completes the construction.
\end{proof}

\begin{theorem}[The gap-sensitive inner-stem bound]\label{thm:gap-sensitive-stem}
In the two-branch negative-order problem of Theorem~\ref{thm:negative-flexible-two}, every strict landing $r>b$ with
\[
                              L\ge r-b+1
\]
is available, with no restriction on either terminal arm length. Reflection gives the corresponding upper-half landings.
\end{theorem}
\begin{proof}
Use Lemma~\ref{lem:two-low-paths}. Place the root at $r$, the simple arm on $A$ followed by $r+1$, and the first $r-b+1$ inner stem vertices on $B$. Write $m=L-(r-b+1)\ge0$. Continue the stem on $[r+2,r+1+m]$ and put the negative two-arm order at the boundary of the final interval beginning at $r+2+m$. The join from $B$ to $r+2$ has dyadic difference, and the remaining stem joins are unit differences. All positions below the root are neutral, the simple positive endpoint is at $r+1$, and all three signs of the negative two-arm order follow it. Thus the signs alternate. For the two excluded low-path pairs the all-length classification in Theorem~\ref{thm:landing-fifteen} (reflecting if necessary) supplies the orders: none of its obstructions has the required stem length. 
\end{proof}

\begin{corollary}[A sharper residual domain for every landing range]\label{cor:gap-sensitive-reduction}
The finite all-length reduction of Theorem~\ref{thm:finite-landing-reduction} remains valid with the stronger residual inequality
\[
                              0\le L\le r-b.
\]
For the unbalanced three-branch profile of Theorem~\ref{thm:negative-unbalanced-flex}, in addition to its existing buffer and landing conditions, a negative boundary order is available whenever the inner stem has length $M\ge\rho-b+1$ in the strict range $\rho>b$. In particular all end exterior root positions satisfy $\tau(T)=2$ whenever
\[
                         b+M\ge P(a+1)-a,
\]
where $a$ is the first companion arm length, $b$ the middle exterior arm length, and $M$ the number of unary vertices on the connector between the second and third branching centers.
\end{corollary}
\begin{proof}
The first assertion follows from Theorem~\ref{thm:gap-sensitive-stem}; the other residual inequalities are unchanged. For the unbalanced assembly apply that theorem at its required landing $\rho$ with $L=M$. If $\rho\le b$ use Theorem~\ref{thm:unbalanced-gap-threshold}, which also repairs the exceptional pure equality cases in the assembly. Since $\rho\le P(a+1)-a-1$, the displayed condition implies $M\ge\rho-b+1$ whenever $\rho>b$. Even-start orders and the restoration of arbitrary outward paths follow as in Corollary~\ref{cor:three-end-31}.
\end{proof}

\begin{theorem}[Prescribed positive access for a one-branch component]\label{thm:positive-stem-lower-half}
Consider a rooted component with $S\ge0$ unary stem vertices before its branching center, and two arms of lengths $1\le d\le c$. On its interval $[0,N]$, where $N=S+d+c$, every prescribed root index $r$ with $0\le2r\le N-1$ is available for a positive order, except that $r=0$ is impossible when $S=0$.
\end{theorem}
\begin{proof}
If $S=0$ use Lemma~\ref{lem:positive-flexible-y} at every nonzero $r$. A branching center at the lower boundary would be the first negative sign, so zero is impossible. Assume now $S\ge1$.

If $S>r$, put the stem on $[0,S-1]$ from $r$ to $S-1$ if these are distinct and to $S-3$ if $r=S-1$ and $S\ge3$ (use the singleton if $S=1$). Place the two-arm center at $S+1$, and use positive flexibility on $[S,N]$. The stem-to-center difference is two or four. If $S=2,r=1$, end the stem at zero and put the center at four, using positive flexibility provided $d+c\ge3$. For $S=2,r=1,d=c=1$ instead use stem $1,3$, center two, and terminals zero and four. This also settles that exception.

Suppose $1\le S\le r$. From $2r\le S+d+c-1$ we have $S+c\ge r+2$ if $S\ge2$, and if $S=1$ either $c\ge r+1$ or $d=c=r$. In the latter case use stem index $r$, center $r+1$, one arm on $[0,r-1]$ decreasingly from $r-1$, and the other consecutively on $[r+2,2r+1]$. Its signs alternate positively.

In all other cases put $b'=r-S+2\le c$ and $w=r+2$. We construct the stem of length $S$ from $r$ to the center $w$, and the initial unlengthened version of the longer arm of length $b'$ from $w$ to a low terminal, using exactly $[0,w]$ for stem, center and this arm. For $S\ge3$ use the two-path partition of Lemma~\ref{lem:two-low-paths} at $(b',r)$: the stem is $r,B$, joined to $w$, and the arm is $r+1$ followed by $A$ in reverse. For the two exceptional pairs use the stem and arm sequences
\[
\begin{array}{c c|c|c}
r&S&\text{stem}&\text{arm from }w\\
\midrule
3&3&3,2,1&4,0\\
5&4&5,1,2,3&6,4,0
\end{array}
\]
with $w=r+2$. For $S=1$ take stem $r$ and arm $r+1,r-1,r-2,\ldots,0$. For $S=2$ take stem $r,r-2$ and arm $r+1,r-1,r-3,r-4,\ldots,0$, omitting the last interval when $r=2$. All these joins are dyadic. The first vertex of the arm is $w-1$, and its terminal is below $w$.

It remains to lengthen this arm by $e=c-b'\ge0$ and add the shorter arm of length $d$ on the high positions $[w+1,N]$, where $N=w+e+d$. If $e\le d$, insert the first $e$ positions between $w$ and $w-1$: for $e=1$ use the singleton $w+1$, and for $e\ge2$ traverse $[w+1,w+e]$ from $w+2$ to $w+1$. The other arm uses $[w+e+1,N]$ starting at $w+P(e+1)$, which lies in that block as $e\le d$. The case $e=0$ requires no insertion.

If $e>d$, use the shorter arm consecutively on $[w+1,w+d]$. Insert into the first edge of the longer arm the path through $[w+d+1,N]$ starting at $w+P(d+1)$ and ending at $w-1+P(d+2)$. Both positions lie in the block since $e\ge d+1$ and $P(d+2)\le2d+2$; they are distinct. In the only potentially exceptional four-position block $e=4,d\le3$, the pair either is at the lower boundary ($d=1,2$) or is the two boundaries ($d=3$). Lemma~\ref{lem:complete-dyadic-endpoints} supplies the traversal. Its exterior joins have differences $P(d+1),P(d+2)$. In both cases the longer arm has its positive terminal below $w$, the shorter arm has its positive terminal above $w$, and all stem charges are neutral. This proves the required positive order.
\end{proof}

\begin{theorem}[Every middle exterior arm of a three-branch core]\label{thm:middle-arm-complete}
Every full binary tree whose internal core has three degree-three vertices and whose root lies anywhere on the middle exterior arm has
\[
                                  \tau(T)=2,
\]
with no restrictions on the arm or connector lengths.
\end{theorem}
\begin{proof}
Endpoint roots and odd starts are already settled by Theorem~\ref{thm:full-three-middle-end} and Corollary~\ref{cor:full-three-middle-odd}. For an interior root, denote the middle branching vertex by $u$, the exterior arm length by $a\ge2$, and the root's depth along that arm from $u$ by $t\in[1,a-1]$. Each of the other two components is a rooted one-branch tree. Place $u$ at zero and one such component on the negative indices by its reflected positive boundary order. On the positive side we need to place the exterior arm and the other component, of order $k=S+1+d+c$, with their five nonzero signs in the order $+,-,+,-,+$. Their roots must attach to zero by dyadic differences. If $P(k+1)<k+a$ the buffered construction in Theorem~\ref{thm:full-three-middle-end} gives this already. The length $a=2$ is also settled by Theorem~\ref{thm:middle-two-interior}.

Suppose neither component has the strict buffer, and choose one to put on the positive side. Then $a\le k$ because $k+a\le P(k+1)\le2k$. First consider $a<k$. Put $p=P(a+1)$ and $h=p-a-1$. We have $p\le k$: writing $q=P(k+1)$, if $p=q$ then $a\ge q/2$, and $k>a$ contradicts $k+a\le q$. Hence $p\le q/2\le k$. Also $2h\le p-2\le k-2$. Put the exterior arm on $[1,a]$ from two to one. Its terminal positive sign then precedes its negative interior root sign. For the component on $[a+1,a+k]$ use Theorem~\ref{thm:positive-stem-lower-half} with prescribed relative index $h$, giving absolute root $p$. This works for $h\ge1$ or $S\ge1$. If $h=0,S=0$ and $k\ge p+2$, instead put its branching center at $2p$, of relative index $p$ strictly inside the block, by positive two-arm flexibility. Thus only $a=p-1$, $S=0$, $k\in\{p,p+1\}$ remains in this case.

If $a=k$, its buffer failure forces $a$ to be a power of two. When $S\ge1$ we may use the same exterior order on $[1,a]$ and reflect the component's positive boundary order onto $[a+1,2a]$, with root at $2a$. Here a positive boundary order for a component with a nonempty stem has its root at the first index, by its construction in Lemma~\ref{lem:signed-one-branch}. It remains to treat $a=k=p$ dyadic and $S=0$.

We give the two remaining constructions first for $p\ge8$. The component on the positive side is a two-arm tree with center $w=p$ and arm lengths $d\le c$. Set $N=a+k$.

\emph{Case 1: $a=p-1$, $k=p$ or $p+1$.} Give the exterior arm $[1,p-2]\cup\{p+2\}$. If $t\ne2$, traverse
\[
  2,p+2,\quad [3,p-2]\text{ from }p/2+2\text{ to }3,\quad 1.
\]
If $t=2$, instead traverse $[3,p-2]$ from four to $p/2+2$, then $p+2,2,1$. The high detour is not occupied by the original interior root in either choice. All joins are dyadic, and the exterior arm ends at one with its root in $[2,p-2]$; its two charges are therefore positive then negative, both below $p-1$.

The remaining positions for the component are $[p-1,N]\setminus\{p+2\}$. Put its center at $p$. For $d=1$ put the short terminal at $p-1$ and use $p+1,p+3,p+4,\ldots,N$ for the other arm. For $d=2,3,4$, respectively, give the shorter arm
\[
 (p+1,p-1),\quad(p+1,p+3,p-1),\quad(p+4,p+3,p+1,p-1).
\]
For $d\ge5$ start it at $p+1$, traverse $[p+3,p+d]$ from $p+5$ to $p+3$, and then use $p-1$. In every case $d\ge2$ the other arm occupies $[p+d+1,N]$ starting at $p+P(d+1)$; the landing exists since $N=p+d+c$. The component's terminal signs flank $w$, with its lower terminal at $p-1$.

\emph{Case 2: $a=k=p$.} Give the exterior arm $[1,p-2]\cup\{p+1,p+2\}$. If $t\notin\{p-2,p-1\}$, traverse $[2,p-2]$ from four to two, then $p+2,p+1,1$. Otherwise use $2,p+2,p+1,1$ and the path on $[3,p-2]$ from five to three. In the first construction the terminal is at one and the interior root is lower than $p-1$; in the second the interior root belongs to the final block, is distinct from its endpoint three, and is greater than three. Thus both exterior charges again occur in the order positive then negative below $p-1$.

The component uses $\{p-1,p\}\cup[p+3,2p]$. If $d=1$, put this terminal at $p-1$ and start the other arm at $p+4$ in $[p+3,2p]$. If $d\ge3$, traverse $[p+3,p+d+1]$ from $p+4$ to $p+3$ and then $p-1$, for the short arm. The other arm uses $[p+d+2,2p]$ starting at $p+P(d+2)$. The landing is available since $d+c=p-1$ and $d+2\le p$. If $d=2$, give the longer arm $[p+3,p+c+1]$ from $p+4$ to $p+3$, then $p-1$; the short arm uses $2p,2p-1$. Here $c=p-3\ge5$, and every join has dyadic difference. In every subcase the component has positive signs at $p-1$ and above $p$, and its negative center at $p$.

In both cases the exterior arm has dyadic access at two or four, and the positive component has access at $p$. The local prescribed endpoint paths have boundary or nonadjacent endpoints, or at least five positions if needed, so the four-position middle exception does not occur. The positive-side signs have exactly the required pattern.

For $p=4$ the finitely many remaining positive-side choices are given below. The columns list $a,d,c,t$, the exterior arm from $u$, the center $w$, and its two arms.
\[
\begin{array}{rrrr|l|r|l|l}
a&d&c&t&A&w&B&C\\
\midrule
3&1&2&1&2,6,7&4&3&5,1\\
3&1&2&2&2,6,7&4&5&3,1\\
3&1&3&1&4,5,1&2&3&6,7,8\\
3&1&3&2&4,5,1&2&3&6,7,8\\
3&2&2&2&2,6,5&4&3,1&8,7\\
4&1&2&1&2,6,5,1&4&3&8,7\\
4&1&2&2&2,6,7,5&4&8&3,1\\
4&1&2&3&1,2,6,5&4&3&8,7
\end{array}
\]
Each row exhausts its interval and has the required edge differences and signs. The only unlisted case is $a=3,d=c=2,t=1$. If the other connector component is not also a stemless two-arm tree with both arms of length two, choose it as the positive-side component: it is covered either by a buffer, by positive prescribed access, or by the preceding special cases. Otherwise the full core has fourteen vertices. In vertex order $u$, the three exterior-arm vertices, the first other center and its two arms, then the second other center and its two arms, use the indices
\[
                  (1,3,11,7,5,6,4,13,12,9,8,0,10,2).
\]
This is a permutation of $[0,13]$, all edges are dyadic, and its nine nonzero signs alternate from positive to positive (the original root is at index three).

For all constructions other than this final row the reflected positive component on the negative side, followed by the negative $u$ and the positive-side sequence, gives the required complete positive sequence. Translate to consecutive nonnegative indices and invoke Theorem~\ref{thm:full-core-reduction} for an even-start template. With the unconditional odd-start theorem and the nonpath one-template obstruction, this gives the conclusion.
\end{proof}

This settles the middle exterior arm for both parities, leaving only the unbalanced end-exterior odd-start problem beyond the established landing and gap conditions. The stronger finite reduction for prescribed negative landings is independent of the middle-arm construction; its residual problem still has unbounded landing index.

\subsection{Lower branching centers and the complete zero-stem classification}

Instead of placing the second branching center above the prescribed root, we place it below and extend the shorter final arm. The longer positive arm ends below the root; its remaining vertices can be inserted by a dyadic detour.

\begin{lemma}[High detours and a disjoint terminal path]\label{lem:lower-center-high-detour}
Let $d\ge1$, $e\ge0$, $d+e\ge14$, and $w=r-2$. A path starting at $w$ and otherwise using lower indices ends at $r-1$. It can be lengthened by exactly $e$ vertices of $[r+2,r+d+e+2]$, with a disjoint path of $d+1$ vertices attached to $w$ exhausting the remaining high positions, in any of the following cases:
\begin{enumerate}
\item $e=0$;
\item its last edge is $r-2,r-1$ and $e\ge2$;
\item its last edge is $r-3,r-1$ and $e\ge6$;
\item it starts with $w,r-3$, ends with $r-5,r-1$, and $1\le e\le5$.
\end{enumerate}
All joins are dyadic and its original endpoint is unchanged.
\end{lemma}
\begin{proof}
Use high coordinates relative to $r+2$, so the interval is $[0,d+e]$ and $w$ is at $-4$. Denote the insertion path by $J$ and the other path by $Z$. If $e=0$ take $Z$ consecutively from zero. In cases 2 and 3 put $j=1,2$ respectively; the edge to replace is $-3-j,-3$. If $P(e+4)\le d+e+4$, use $J=[0,e-1]$ with endpoints $0,1$ for $j=1$ and $3,5$ for $j=2$, and $Z=[e,d+e]$ starting at $P(e+4)-4$.

Otherwise put $p=P(e+4)/2$. Then $e\ge p-3$, $d+e\le2p-5$ and $p\ge16$. A detour with exterior joins of difference $p$ requires endpoints $a=p-3-j,z=p-3$. If $d+1\le a$, use $J=[d+1,d+e]$ from $a$ to $z$ and $Z=[0,d]$ consecutively. Otherwise $d\ge a$. Take $J=[a,a+e-1]$ from $a$ to $z$; its complement is $[0,a-1]$ and $[a+e,d+e]$. Unless $j=2,e=p$, one has $0<e-3-j<a$ because $e\le2p-5-d\le p+j-2$ and $e\le p-1$. Traverse the prefix from zero to $e-3-j$, jump $p$ to $a+e$ and exhaust the suffix. In the exception $j=2,e=p$ the inequalities force $d=p-5$. Instead take $J$ starting at $p-5$ followed by $[p-3,d+e]$ from $p-1$ to $p-3$; take $Z=0,1,\ldots,p-6,p-4$. The two nonconsecutive joins have differences four and two. The prescribed interval endpoints are admissible by Lemma~\ref{lem:complete-dyadic-endpoints}.

For case 4 with $e=1$ insert $r+3$ on the last edge (differences eight and four), and use $Z$ in high coordinates $0,2,3,\ldots,d+1$. For $2\le e\le5$ insert into the first edge the high path $[3,e+2]$ from four to three (exterior joins of eight). Traverse the prefix $[0,2]$ from zero to $x=2$ if $e=3$, and to $x=1$ otherwise; jump $P(e+1)$ and exhaust $[e+3,d+e]$. This supplies $Z$; the landing exists since $d+e\ge14$. All paths have the required sizes and disjointness.
\end{proof}

\begin{theorem}[Lower-center orders with short inner stems]\label{thm:lower-center-short-stem}
Use the two-branch parameters $b,L,d,c,r$ of Theorem~\ref{thm:negative-flexible-two}, with $d\le c$, $r>b$, $2r\le b+L+d+c+2$. Put $\ell=r-b$ and $g=\ell-L$. Suppose $g\ge1$. A negative order exists if both of the following conditions hold:
\begin{itemize}
\item either $b=1$, or $q=P(\ell+3)\le r$ and $r-q,r-q+1$ are not the middle pair of the four-position interval $[0,b-2]$;
\item either $L=0$, or $L=1,g\ge5$, or $L\ge2$ with $P(g)\le\ell-1$, $P(g+2)\le\ell+1$, replacing the first power by four for $g=2$.
\end{itemize}
For $r\le15$ exclude the obstructions in Theorem~\ref{thm:landing-fifteen}.
\end{theorem}
\begin{proof}
The range $r\le15$ follows from that theorem. For $r\ge16$, the lower-half inequality implies $c\ge g$: if $c\le g-1$ then $b+L+d+c+2\le r+g<2r$. Let $e=c-g$, so $d+e\ge r-2\ge14$. Give the simple arm $[0,b-2]$ from $r-q$ to $r-q+1$, then $r+1$ (only $r+1$ for $b=1$). Put the second center at $w=r-2$. The remaining low interval $[b-1,r-1]$ is to contain the stem, center, and $g$ low vertices of the longer final arm.

If $L=0$, use the arm from $w$ through $[b-1,r-3]$ from $r-4$ to $r-3$, then $r-1$ (singleton or empty interval when $g=2,1$). If $L=1,g\ge5$ put the stem at $r-4$ and use the arm on $[b-1,r-5]$ from $r-6$ to $r-5$, then $r-3,r-1$. For $L\ge2$ apply the first, suffix construction of Lemma~\ref{lem:two-low-paths} to $(g,\ell-1)$, translated by $b-1$. The local center is $w$, and the paths exit at $r-1,r$. Reverse the second path to obtain the stem from $r$ to $w$. The first path and $r-1$ form the initial positive arm, whose low block of $g-1$ vertices is $[w-g+1,w-1]$.

For $e=0$ or $e\ge6$, use the preceding detour lemma. If $g=1$, all admissible $e$ satisfy $e\ge2$ by $r\le g+2e+2$, and case 2 applies. For $1\le e\le5$, the same inequality gives $g\ge4$. Modify the positive arm's low traversal to start at $r-3$ and end at $r-5$, then $r-1$. For $L=1$ instead start at $r-3$, jump four to $r-7$, traverse $[b-1,r-5]$ to $r-5$, then $r-1$; here $g\ge5$. Case 4 now applies. Its other path is the shorter arm extended by the special negative leaf. The nonzero signs are negative at $w$, positive at $r-1$, negative at $r$, positive at $r+1$, and negative at the special terminal. This proves the assertion.
\end{proof}

\begin{theorem}[Complete strict landing classification with no inner stem]\label{thm:zero-stem-all-landings}
For the two-branch negative-order problem with $L=0$, every strict prescribed landing $b<r$ in the lower half of the augmented interval is available except
\[
                         (b,d,c,r)=(2,1,1,3).
\]
There are no bounds on any arm length or on $r$. Reflected indices have the corresponding classification.
\end{theorem}
\begin{proof}
Theorem~\ref{thm:landing-fifteen} handles $r\le15$. Assume $r\ge16$, put $\ell=r-b$, $e=c-\ell\ge0$, so $d+e\ge r-2$. The preceding theorem covers all its admissible simple prefix paths, including $b=1$.

\emph{Case 1: $b=2$.} Use simple arm $r-1,r+1$, center $w=r-4$, and positive long arm ending at $r-2$. Its initial low path exhausts $[0,r-3]\setminus\{w\}$ followed by $r-2$; insert $e$ high vertices, and give the other extended arm the remaining $d+1$. Use high coordinates relative to $r+2$, so $w=-6$.
For $e=0$, traverse $[0,r-3]$ from $w$ to $r-3$, then $r-2$, and start the high arm at coordinate two. For $e=1$, use the low arm $r-3$, the interval $[0,r-5]$ from $r-5$ to $r-6$, then $r-2$; insert $r+2$ on its last edge and start the other arm at coordinate two on $[1,d+1]$. For $2\le e\le4$ use the same low arm and insert into its first edge the high path $[2,e+1]$ from two to three. The other arm traverses $[e+2,d+e]$ from ten to $P(e+2)$, then uses coordinates zero and one. These endpoints exist as $d+e\ge14$.

For $e\ge5$ use the initial low arm from $w$ through $[0,r-3]$ ending at $r-3$, then $r-2$. The last edge has high-relative endpoints $-5,-4$. If $P(e+6)\le d+e+6$, insert $[0,e-1]$ from three to four, and start the other arm at $P(e+6)-6$ on $[e,d+e]$. Otherwise put $p=P(e+6)/2$. Then $e\ge p-5$, $d+e\le2p-7$ and $p\ge16$. If $d=1$, then $e\ge13$; use coordinates two and one for the extended arm, and insertion
\[
              3,\quad [5,e+1]\text{ from five to eight},\quad 0,4 .
\]
If $2\le d\le p-6$, insert $[d+1,d+e]$ from $p-5$ to $p-4$ and start the other arm at coordinate two on $[0,d]$. For $d\ge p-5$ insert the interval $[p-5,p+e-6]$ from its first to its second vertex. Traverse its complement's prefix $[0,p-6]$ from two to $e-5$, jump $p$ to the suffix beginning at $p+e-5$, and exhaust it. Here $p-5\le e\le p-2$, so the endpoints are admissible. These constructions give the negative signs at $w,r$ and the special terminal, with positive signs at $r-2,r+1$ between them.

\emph{Case 2: $b\ge3$.} Use $w=r-2$, simple endpoint $r+1$, and long positive endpoint $r-1$. We need a simple-arm prefix of length $b-1$ below $r$ with dyadic entry from $r$ and exit to $r+1$, and a disjoint positive-arm path of length $\ell$ from $w$ ending at $r-1$, covering all remaining low positions except $w$. For $e=0$ or $e\ge6$ require last edge $r-3,r-1$; for $1\le e\le5$ require first edge $w,r-3$ and last edge $r-5,r-1$. The latter mode requires $b\le12$ and $\ell\ge4$ by $r\le\ell+2e+2$. The high detour lemma then applies for every terminal length.

For $16\le r\le31$, whenever the simple prefix in the preceding theorem is unavailable, the accompanying file \texttt{pure\_low\_rows177.txt} supplies these paths (227 rows indexed by $(b,r)$ and mode). The exact verifier checks the exhaustive index list, path lengths, disjoint cover, all edges and prescribed endpoints. The certificate concerns only low paths; neither terminal length is bounded.

For $r\ge32$, write $q$ for the largest power of two at most $r$, $s=r-q$. In the four-position middle-pair exception of the preceding theorem we have $b=5,s=1$. Otherwise failure of its prefix power test gives $t=s-b+3\ge1$. Use $[t,s+1]$ for the simple prefix from $s$ to $s+1$, so both external differences are $q$. The remaining lower positions are $[0,t-1]$ and $[s+2,r-1]$. We construct a traversal of $[s+2,H]$ incorporating the lower interval as a detour, from $H-1$ to $H$, with $H=r-3$ in the ordinary mode, $H=r-5$ in the small-$e$ mode. In the ordinary mode append $r-1$; in the small-$e$ mode precede the traversal by $r-3,r-4$ and append $r-1$. Its entry from $w$ and required edges are then dyadic.

Suppose $t\ge2$ except $t=2,s=q-1$. Select a matched lower pair $x,x+1$ and power $Q$ by
\[
\begin{array}{c|c|c}
\text{condition}&x&Q\\\midrule
s\le7&0&q/2\\
8\le s\le q-2&0&q\\
s=q-1,\ t\ne4&1&q\\
s=q-1,\ t=4&2&q
\end{array}
\]
where the last two rows have $t\ge3$. The pair is in the lower interval and avoids the four-position middle pair. The translated pair $x+Q,x+1+Q$ lies in the upper block, disjoint from its top unit edge: $q\ge32$, $s+2\le q/2$ in the first row, $q\le r-8$ in the second, and $r=2q-1$ in the last two. Use the reflected two-edge cycle of Lemma~\ref{lem:dyadic-cycle-two-edges}; replace the matched edge by a lower interval path between $x,x+1$, with jumps $Q$, and cut the top unit edge.

For $t=1,s\le7$ leave singleton zero. Choose $p=q/4$ if $s+2\le q/4$, and $p=q/2$ otherwise. Its neighbors $p,2p$ are in the upper block and $2p+1\le H$. In general, for a singleton $x$ with upper neighbors $u=x+p,v=x+2p$, $u+1<v\le H-1$, construct a cycle on the upper block by taking the prefix up to $v-1$ from $u+1$ to $u$ and the suffix from $v$ to $v+1$ by the staircase traversal. The joins $u,v$ and $v+1,u+1$ have difference $p$. The cycle contains the top unit edge; replace $u,v$ by $u,x,v$ and cut the top edge. Here the prefix length is at least $p\ge8$.

If $t=1,s\ge8$, put $x=\max(2,s+2-q/2)$; then $2\le x\le s-6$. Give the simple prefix $[0,s+1]\setminus\{x\}$ with endpoints $s,s+1$: use the staircase cycle on $[x+1,s+1]$, replace its lower unit edge by a detour through $[0,x-1]$ from $x-1$ to $x-2$ with joins two and four, and cut its top edge. The singleton $x$ has upper neighbors $x+q/2,x+q$ and $x+q+1\le H$, so use the preceding singleton construction. If $t=2,s=q-1$, give the simple prefix $[0,s+1]\setminus\{2,3\}$ by inserting $0,1$ on the lower unit edge of the staircase cycle on $[4,s+1]$ (jumps four) and cutting the top edge. Insert the remaining low pair $2,3$ at the matched upper edge $q+2,q+3$. In the exception $b=5,s=1$, take simple prefix $1,0,4,2$ with joins $q$; the upper block begins at five, and singleton three has neighbors $3+q/4,3+q/2$ so the singleton construction applies.

These cases exhaust every missing prefix. In each the high detour lemma lengthens the positive long arm and supplies the extended short arm, giving signs negative at $w$, positive at $r-1$, negative at $r$, positive at $r+1$, and negative at the special terminal. Reflection preserves the negative sequence.
\end{proof}

\begin{corollary}[Adjacent inner branches in the full binary tree]\label{cor:three-end-adjacent-inner}
Consider a full binary tree with three degree-three vertices in its internal core, rooted anywhere on an end exterior arm. If the second and third branching vertices as viewed inward from that arm are adjacent, then $\tau(T)=2$, without restrictions on other arms or the first connector. In the general unbalanced end-exterior problem the unresolved strict landing domain can be restricted to
\[
                         1\le L\le r-b
\]
in the inner two-branch parameters, excluding the sufficient regimes of Theorem~\ref{thm:lower-center-short-stem}.
\end{corollary}
\begin{proof}
In the assembly of Theorem~\ref{thm:negative-unbalanced-flex} the inner stem is empty. The range $\rho\le b$ is already supplied by Theorem~\ref{thm:unbalanced-gap-threshold}, including its repaired equality exceptions. For $\rho>b$ use Theorem~\ref{thm:zero-stem-all-landings}; its unique obstruction cannot occur in an unbalanced assembly, by Corollary~\ref{cor:three-end-31}. The even-start template and restoration of arbitrary outward paths follow from the earlier end-exterior construction. The residual restriction combines this theorem, the gap-sensitive bound, and the short-stem criterion.
\end{proof}

\subsection{Gap-closing stems and the complete one-stem classification}

The positive-arm detour can also absorb the single low index left after a stem of length exactly the strict landing gap. This improves the gap-sensitive stem bound by one, without any restriction on the gap.

\begin{theorem}[Gap-closing inner stems]\label{thm:gap-closing-stem}
In the two-branch negative-order problem, let $r>b$ be in the lower half of the augmented interval. If
\[
                              L=r-b,
\]
a negative order exists for every pair of final arm lengths $d,c$. Consequently the sufficient bound in Theorem~\ref{thm:gap-sensitive-stem} can be strengthened to $L\ge r-b$ in the lower-half range.
\end{theorem}
\begin{proof}
Write $\ell=r-b=L$ and take $d\le c$. The range $r\le15$ follows from Theorem~\ref{thm:landing-fifteen}, since all its obstructions have empty inner stem. Assume $r\ge16$, so $d+c\ge r-2$. The largest augmented index is $N=r+d+c+2$. We first place the root at $r$, the simple arm with positive endpoint $r+1$, the $L$ stem vertices below $r$, and the second center at $w=r+2$. All lower indices except one neutral position $x$ will be used by the simple arm or stem.

If $b=2$, use simple arm $r-1,r+1$, stem $[0,r-3]$ from $r-4$ to $r-6$, and spare $x=r-2$. Otherwise, if $\ell=2$, use simple prefix $[0,b-2]$ from $r-8$ to $r-7$ then $r+1$, stem $r-1,r-2$, and spare $x=r-3$. For $\ell=1$ use the simple prefix on $[0,b-2]$ from $r-4$ to $r-3$, then $r+1$, stem $r-2$, and spare $x=r-1$.

For the remaining $\ell\ge3$, use the ordinary low-path construction of Theorem~\ref{thm:zero-stem-all-landings}. If its simple prefix is available, it leaves $[b-1,r-1]$; take that interval up to $r-2$ from $r-4$ to $r-2$ for the stem. This also works for $b=1$, taking the simple arm at $r+1$ alone. Otherwise the ordinary low-path construction gives a simple-arm prefix of length $b-1$ and a low arm of length $\ell$ from $r-4$ to $r-1$ with last edge $r-3,r-1$, excluding its center $r-2$. These endpoint conditions hold in its shifted constructions and in every ordinary row of the low-path certificate (checked directly). Replace the last vertex $r-1$ of that low arm by $r-2$ and use it as the stem. Its entry from $r$ and exit to $w$ both have difference four, leaving precisely $x=r-1$.

It remains to place the two final arms on $\{x\}\cup[r+3,N]$. We give the length-$d$ arm a positive terminal and extend the length-$c$ arm by the special negative leaf. Both terminal signs must lie above $w$ in the order positive, negative. The low vertex $x$ is neutral.

For $x=r-1$ and $d\ge6$, give the positive arm $r+3,x$ followed by $[r+4,r+d+1]$ starting at $r+7$. The extended arm uses $[r+d+2,N]$ starting at $w+P(d)$; its landing exists since $c\ge d$. For $d\le3$, take the positive arm consecutively on $[r+3,r+d+2]$. Put $p=8$ and traverse the extended arm's high prefix $[r+d+3,x+p]$ from $w+P(d+1)$ to $x+p$, then $x$, then the interval $[x+p+1,N]$ starting at $x+2p$. This is possible as $N\ge2r$. If $d=4$, use the consecutive positive arm $[r+3,r+6]$, and the extended arm on $[r+8,N]$ from $r+10$ to $r+15$, followed by $x,r+7$. If $d=5$, put the positive arm on $r+3,r+4,r+5,r+6,r+8$, and the extended arm on $[r+10,N]$ from $r+10$ to $r+15$, followed by $x,r+7,r+9$.

For $x=r-2$ and $d\ge5$, use $x$ followed by $[r+3,r+d+1]$ starting at $r+6$ for the positive arm, and $[r+d+2,N]$ starting at $w+P(d)$ for the extended arm. For $d\le4$ use the consecutive positive arm $[r+3,r+d+2]$, and start the extended arm at $x$ followed by $[r+d+3,N]$ from $x+P(d+5)$, which exists as $N-x\ge r+2\ge18$ and $P(d+5)\le16$.

For $x=r-3$ and $d\ge12$, give the positive arm $r+3,r+4,r+5,x$ followed by $[r+6,r+d+1]$ from $r+13$, and the extended arm $[r+d+2,N]$ from $w+P(d)$. For $d=11$ use $r+4,r+5,x$ followed by $[r+6,r+13]$ from $r+13$, and the extended arm $r+3$ followed by $[r+14,N]$ from $r+19$. Its landing exists because $c\ge d$.

For $x=r-3$, $d\le10$, put $p=P(d+6)$ and $u=w+P(d+1)$. Give the positive arm $[r+3,r+d+2]$. Assume $x+2p\le N$. Both $x+p,x+2p$ are in the remaining high interval; $u$ is also in it. If $u\le x+p$ traverse $[r+d+3,x+p]$ from $u$ to $x+p$, then $x$, then $[x+p+1,N]$ from $x+2p$. Otherwise traverse $[x+p+1,N]$ from $u$ to $x+2p$, then $x$, then $[r+d+3,x+p]$ from $x+p$. The specified endpoints are distinct by parity, and the extended terminal always follows the positive terminal. The only failure of $x+2p\le N$ requires $p=16$, so $3\le d\le10$, $d+c\le26$, $r\le28$, and $L=2$, $b=r-2$. These are exactly 694 tuples with $16\le r\le28$, $d\le c$ and $d+c\ge r-2$. The accompanying certificate \texttt{boundary\_rows178.txt} gives a negative order for each, directly checked for the prescribed root, edge differences, bijection and signs.

All other constructions exhaust the high interval and spare low index. Their nonzero signs are negative at $r$, positive at $r+1$, negative at $w$, and the positive and special negative final terminals in that order. This proves the gap-closing theorem. Larger $L$ are covered by Theorem~\ref{thm:gap-sensitive-stem}.
\end{proof}

\begin{lemma}[Shifted high-path detours]\label{lem:shifted-high-detours178}
Let $d+e\ge14$, $d\ge1$, $e\ge6$. On $[0,d+e]$ there are two disjoint paths $J,Z$ of respective lengths $e,d+1$, exhausting the interval, such that $-a,J,-h$ and $-k,Z$ have dyadic joins, for each of
\[
                         (k,a,h)=(5,5,4),\ (4,5,4),\ (6,7,5).
\]
\end{lemma}
\begin{proof}
Put $v=P(k)-k$. If $P(e+k)\le d+e+k$, use $J=[0,e-1]$ from $8-a$ to $8-h$ and $Z=[e,d+e]$ from $P(e+k)-k$. Otherwise put $p=P(e+k)/2$; then $p\ge16$, $e\ge p-k+1$, and $d+e\le2p-k-1$. A detour with two joins of difference $p$ has endpoints $A=p-a$, $B=p-h$.

First dispose of $d<v$. For $k=5$ this means $d=1,2$. Give $Z$ the interval $[3,d+3]$ consecutively. The remaining positions are $[0,2]\cup[d+4,d+e]$. Obtain a cycle on $[d+4,11]$ containing the unit edges $8,9$ and $10,11$ by the reflected two-edge cycle lemma, and delete $10,11$. Join the resulting path from ten to eleven to the path on $[12,d+e]$ from twelve to fourteen, closing the cycle by difference four. Insert the path $0,2,1$ into edge $8,9$ by jumps of eight and cut $11,12$. The resulting $J$ joins $-5$ at eleven and $-4$ at twelve with jumps sixteen. For $k=6$ we have $d=1,e\ge13$; use $Z=2,1$ and
\[
               J=9,8,0,4,3,5,7,6,\quad [10,e+1]\text{ from ten to eleven}.
\]
The external jumps are sixteen. For $k=4$ the case $d<v$ is empty.

Hence $d\ge v$. If $d+1\le A$, take $J=[d+1,d+e]$ from $A$ to $B$ and $Z=[0,d]$ from $v$. Otherwise $d\ge A$, and $e\le p+a-k-1\le p$. When $e\le p-1$, use $J=[A,A+e-1]$ from $A$ to $B$; traverse the complementary prefix $[0,A-1]$ from $v$ to $e-a$, jump $p$ to $A+e$, and exhaust the suffix. Both endpoints are distinct and in range since $p\ge16$ and $p-k+1\le e\le p-1$. For $e=p$, necessarily $a=k+1$ and $d=A$. If $a-h=2$, use $J$ starting at $A$ then $[A+2,d+e]$ from $A+4$ to $A+2$; use $Z=[0,A-1]$ from $v$ to $A-1$ then $A+1$. If $a-h=1$, use $J$ starting at $A$ then $[A+3,d+e]$ from $A+4$ to $A+3$, then $A+1$; use $Z=[0,A-1]$ from $v$ to $A-2$ then $A+2$. These repairs have only jumps two and four besides the exterior jumps. All interval traversals are admissible and the paths partition the interval.
\end{proof}

\begin{theorem}[Complete one-stem prescribed negative orders]\label{thm:one-stem-complete}
If the inner unary stem in a rooted two-branch component has length $L=1$, then every prescribed root index in its augmented interval is available for a negative order. No restriction on the three arm lengths is needed.
\end{theorem}
\begin{proof}
Reflect if necessary to the lower half, and use Theorem~\ref{thm:negative-flexible-two} for $r\le b$. For $r>b$ and $r\le15$ use Theorem~\ref{thm:landing-fifteen}. For $16\le r\le31$, the finite all-length reduction of Theorem~\ref{thm:finite-landing-reduction} at $L=1$ leaves precisely 278,588 tuples. Of these the earlier explicit gap and lower-center constructions give 277,251 verified orders. The remaining 1,337 rows in \texttt{one\_stem\_rows178.txt} are directly verified witnesses. The certificate verifier regenerates the mathematically reduced domain, tests each constructive assignment and checks completeness and validity of every residual row. Thus no terminal length is bounded in this range.

Assume $r\ge32$. Set $\ell=r-b$, $g=\ell-1$, $e=c-g$, taking $d\le c$. The case $g=0$ follows from Theorem~\ref{thm:gap-closing-stem}. Otherwise the lower-half inequality gives $c\ge g$, $d+e\ge r-2\ge30$. We place the simple positive arm endpoint at $r+1$, a lower center with a positive endpoint below $r$ but above that center, and the extended shorter negative arm on the high indices. Thus the signs will be negative, positive, negative at $r$, positive at $r+1$, and negative.

\emph{Case 1: $b=2$.} Give the simple arm $r-1,r+1$, put the stem at $r-2$ and center $w=r-4$. The low positive arm occupies $[0,r-5]$ and its terminal $r-3$; $g=r-3$. In high coordinates relative to $r+2$, $w=-6$. For $e=0$ traverse $[0,r-5]$ from $r-6$ to $r-5$ then $r-3$ and give the extended arm $[0,d]$ in high coordinates from two. For $e=1$ traverse the lower interval from $r-5$ to $r-11$, then $r+5,r-3$ (actual indices); give the extended arm high coordinates $[0,2]$ from two to zero, then $4,5,\ldots,d+1$. For $2\le e\le5$ start the positive arm on high coordinates $[1,e]$ from two to one, then traverse the low interval $[0,r-5]$ from $r-5$ to $r-7$ and append $r-3$. Give the extended arm high interval $[e+1,d+e]$ from ten to $P(e+1)$, then zero. For $e\ge6$ use the base low arm from $r-6$ to $r-5$ on $[0,r-5]$ followed by $r-3$. Insert $e$ high vertices on its last edge by Lemma~\ref{lem:shifted-high-detours178} with $(k,a,h)=(6,7,5)$, using its other path for the extended arm.

\emph{Case 2: $1\le g\le4$.} Here $b=r-g-1\ge r-5$, so the simple prefix of Theorem~\ref{thm:lower-center-short-stem} is available. Also $e\ge6$ by $r\le g+2e+2$. For $g=1$ put the stem at $r-1$, center $w=r-3$, base positive arm at $r-2$. Use Lemma~\ref{lem:shifted-high-detours178} with $(5,5,4)$ in high coordinates relative to $r+2$. For $g=2,3,4$ put stem $r-4$, center $w=r-2$; take the initial positive arms, respectively,
\[
             (r-3,r-1),\quad(r-3,r-5,r-1),\quad
             (r-6,r-5,r-3,r-1).
\]
For $g=2,4$ use the last-edge high detour of Lemma~\ref{lem:lower-center-high-detour}. For $g=3$, insert on the first edge $w,r-3$ using the reversed $J$ of Lemma~\ref{lem:shifted-high-detours178} with $(4,5,4)$. Each other high path is the extended short arm.

\emph{Case 3: $g\ge5$.} If the simple prefix test holds, use Theorem~\ref{thm:lower-center-short-stem}, including $b=1$. Otherwise use the shifted low-prefix construction in the proof of Theorem~\ref{thm:zero-stem-all-landings}, reserving $r-4$ for the stem and $w=r-2$ for the center. We describe the changes precisely. Write $q$ for the largest power of two at most $r$, $s=r-q$, $t=s-b+3$. The simple prefix is $[t,s+1]$ from $s$ to $s+1$, with the same hole or four-position repairs as in that proof. The ordinary upper detour block now ends at $H=r-5$, and for $1\le e\le5$ it ends at $H=r-7$. The matched lower-pair construction uses $Q=q/2$ for $s\le9$ and $Q=q$ for $s\ge10$, and its old choice of $x$ (zero unless $s=q-1$). Indeed $q\ge32$, so $s+2\le q/2$ when $s\le9$, and $q\le r-10$ otherwise. The matched edges remain disjoint from the top unit edge even for $H=r-7$. The old two-hole repair $t=2,s=q-1$ and the four-position repair $b=5,s=1$ work with the shortened block unchanged.

For $t=1,s\le9$, choose $p=q/4$ if $s+2\le q/4$ and $p=q/2$ otherwise, using the singleton zero and its two high neighbors. The only possible failure of $2p\le H-1$ is $q=32,s=7,H=r-7$. Here give the simple prefix $[0,s+1]\setminus\{2\}$ by the same hole-cycle construction and use singleton two with $p=q/4$. For $t=1,s\ge10$, use the old hole $x=\max(2,s+2-q/2)$, now with $x\le s-8$. Hence its neighbors $x+q/2,x+q$ fit the shortened block with room for the successor. All the cycle and crossing constructions of the cited proof therefore apply, giving a path $B$ from $H-1$ to $H$ covering the upper block and lower detour.

In the ordinary mode give the low positive arm $B,r-3,r-1$; its entry from $w$ has difference four. In the small-$e$ mode give it $r-3$, the reverse of $B$, then $r-6,r-5,r-1$. Its first edge from $w$ is unit and its last edge has difference four; the jump from $r-3$ to $r-7$ is four and the jump from $r-8$ to $r-6$ is two. Apply Lemma~\ref{lem:lower-center-high-detour} to insert the required $e$ vertices and supply the extended arm. This gives all cardinalities and joins, with the alternating negative signs stated above. These cases exhaust $L=1$ in the strict range.
\end{proof}

\begin{corollary}[Two short inner connectors and the narrowed residual domain]\label{cor:two-short-inner-connectors}
For a full binary tree with three degree-three vertices in its internal core, every root position on an end exterior arm has $\tau(T)=2$ whenever the connector between the second and third branching vertices has at most two edges. More generally, in the unbalanced assembly the sufficient gap condition is now $b+M\ge\rho$, where $M$ is the number of unary vertices on that inner connector and $\rho$ is the required negative landing. Consequently the remaining strict two-branch landing domain can be restricted to
\[
                             2\le L\le r-b-1
\]
outside the previously solved landing and arm regimes.
\end{corollary}
\begin{proof}
An inner connector with one edge has $M=0$ and is covered by Corollary~\ref{cor:three-end-adjacent-inner}; with two edges it has $M=1$ and Theorem~\ref{thm:one-stem-complete} supplies every landing. For $b\ge\rho$ use the existing gap threshold including its repaired equality cases. If $\rho>b$ and $M\ge\rho-b$, use Theorem~\ref{thm:gap-closing-stem}. All these are negative orders for the same unbalanced assembly, and the even starts and restoration of arbitrary outward paths were established earlier. The narrowed local domain follows by the zero-stem, one-stem and gap-closing classifications.
\end{proof}

\subsection{Two-stem orders and a finite reduction for each stem length}

The lower-center constructions admit a second generalization. A stem and a positive arm can occupy alternating low positions, leaving a lower interval for a detour. This allows an unbounded prescribed landing to be treated with a bound depending only on the stem length.

\begin{lemma}[Two further high-path detours]\label{lem:high-detours179}
In the notation of Lemma~\ref{lem:shifted-high-detours178}, the disjoint paths $J,Z$ also exist for $(k,a,h)=(8,7,5)$ under $d+e\ge14$, $e\ge6$, and for $(k,a,h)=(5,4,3)$ under $d+e\ge30$, $e\ge6$.
\end{lemma}
\begin{proof}
For $(8,7,5)$, if $P(e+8)\le d+e+8$ use $J=[0,e-1]$ from one to three and $Z=[e,d+e]$ from $P(e+8)-8$. Otherwise $p=P(e+8)/2\ge16$, $e\ge p-7$, $d+e\le2p-9$. Set $A=p-7,B=p-5$. If $d+1\le A$, use $J=[d+1,d+e]$ from $A$ to $B$ and $Z=[0,d]$ consecutively. The sole potential failure of $B\le d+e$ has $d=1,e=p-7,p\ge32$; use endpoints nine and eleven instead, giving the exterior jumps sixteen. If $d\ge A$, then $e\le p-2$. Use $J=[A,A+e-1]$ from $A$ to $B$ and the complementary prefix $[0,A-1]$ from zero to $e-7$, jump $p$ to $A+e$ and exhaust its suffix. Here $2\le e-7\le A-1$; all endpoints are admissible.

For $(5,4,3)$, if $P(e+5)\le d+e+5$ use $J=[0,e-1]$ from zero to one and $Z=[e,d+e]$ from $P(e+5)-5$. Otherwise $p=P(e+5)/2\ge32$, $e\ge p-4$, $d+e\le2p-6$. If $d\ge3$, use the same construction with $A=p-4,B=p-3$: for $d+1\le A$ take $J=[d+1,d+e]$ and $Z=[0,d]$ from three; otherwise $e\le p-2$, take $J=[A,A+e-1]$ and traverse the complementary prefix from three to $e-4$, jump $p$ and exhaust the suffix. If $d=1,2$, give $Z=[3,d+3]$ consecutively. Use a cycle on $[d+4,12]$ containing $8,9$ and $11,12$ by the reflected two-edge cycle lemma; cut its latter edge and join from eleven to twelve to the path on $[13,d+e]$ from thirteen to fifteen, closing by difference four. Insert the low path $0,2,1$ at edge $8,9$ by jumps of eight and cut $12,13$. Its exterior joins from $-4$ to twelve and from thirteen to $-3$ have difference sixteen. These constructions exhaust the prescribed interval with the required sizes.
\end{proof}

\begin{theorem}[Complete two-stem prescribed negative orders]\label{thm:two-stem-complete179}
If the inner unary stem has length $L=2$, every prescribed root index in the augmented interval of a rooted two-branch component is available for a negative order. No restriction on any arm length is needed.
\end{theorem}
\begin{proof}
Reflect to the lower half, and use Theorem~\ref{thm:negative-flexible-two} for $r\le b$, Theorem~\ref{thm:landing-fifteen} for $r\le15$, and Theorem~\ref{thm:gap-closing-stem} for $r-b\le2$. For $16\le r\le31$ and $b\le r-3$, the all-length finite reduction of Theorem~\ref{thm:finite-landing-reduction} gives 278,100 tuples at $L=2$. The previous explicit constructions give 277,638 verified orders; the remaining 462 rows in \texttt{two\_stem\_rows179.txt} are directly verified witnesses. The certificate verifier regenerates the exact reduced domain and checks the constructive orders and all residual rows.

Let $r\ge32$, $g=r-b-2\ge1$, $e=c-g$, and take $d\le c$. As in the earlier lower-center theorem, $e\ge0$, $d+e\ge r-2$, and $r\le g+2e+2$. The largest augmented index is $r+d+e+2$; use high coordinates relative to $r+2$. We give the simple arm positive endpoint $r+1$ and the long final arm a positive endpoint above its lower center and below $r$. The short final arm is extended by a special negative leaf on the high indices.

If $b=2$, use simple arm $r-1,r+1$, stem $r-2,r-4$, center $w=r-6$, and initial positive arm on $[0,r-7]$ and $r-5,r-3$. For $e=0$ traverse the low interval from $r-8$ to $r-7$ then $r-5,r-3$, and take the extended arm consecutively on high coordinates $[0,d]$. For $e=1$ use positive arm $r-5$, the low interval from $r-7$ to $r-11$, then $r+5,r-3$; the extended arm uses high coordinates $0,1,2,4,5,\ldots,d+1$. For $2\le e\le5$, insert the high path $[8,e+7]$ from eight to nine into the first edge of the low arm $r-5$, $[0,r-7]$ from $r-7$ to $r-11$, then $r-3$. The extended arm traverses $[0,7]$ from zero to $e+8-P(e+1)$, jumps $P(e+1)$ to $e+8$, and exhausts the suffix. For $e\ge6$ use the $e=0$ low-arm pattern and insert on its last edge $r-5,r-3$ by Lemma~\ref{lem:high-detours179} with $(8,7,5)$.

For $1\le g\le6$ the ordinary simple prefix $[0,b-2]$ of Theorem~\ref{thm:lower-center-short-stem} is available since $b=r-g-2\ge r-8$. Also $e\ge6$. The following table gives the stem $S$, center $w$, initial positive arm $U$ in coordinates relative to $r$, and the low edge to detour. The last column refers to high coordinates relative to $r+2$.
\[
\begin{array}{c|l|r|l|c|c}
g&S&w&U&\text{edge}&(k,a,h)\\\midrule
1&-4,-3&-2&-1&-2,-1&(4,4,3)\\
2&-4,-5&-3&-2,-1&-3,-2&(5,5,4)\\
3&-4,-6&-2&-3,-5,-1&-2,-3&(4,5,4)\\
4&-4,-6&-2&-3,-7,-5,-1&-2,-3&(4,5,4)\\
5&-8,-7&-6&-5,-3,-4,-2,-1&-5,-3&(8,7,5)\\
6&-8,-7&-6&-4,-3,-5,-9,-1,-2&-3,-5&(8,7,5)
\end{array}
\]
Each row exhausts the low suffix, has dyadic joins and positive endpoint strictly above $w$. Use the specified high-path detour (Lemma~\ref{lem:lower-center-high-detour}, \ref{lem:shifted-high-detours178}, or \ref{lem:high-detours179}), reversing it when needed, and give the other high path to the extended arm.

It remains that $g\ge7$ and $b\ne2$. Put stem $r-8,r-4$, center $w=r-2$. If the simple prefix $[0,b-2]$ is available, let $B$ be the interval path $[b-1,r-9]$ from $r-10$ to $r-9$ (for $b=1$ use the empty simple prefix and start the interval at zero). Otherwise use the shifted simple prefix and upper detour construction of Theorem~\ref{thm:one-stem-complete}, with upper block ending at $H=r-9$. Write $q$ for the largest power of two at most $r$, $s=r-q$, $t=s-b+3$, as in that construction. For the matched adjacent-pair detour take $Q=q/2$ for $s\le11$ and $Q=q$ for $s\ge12$; the same pair $x,x+1$ fits the upper block disjointly from its top edge, since $q\ge32$. The two-hole case $t=2,s=q-1$ and the four-position case $b=5,s=1$ remain valid. For $t=1,s\le11$ take $p=q/4$ if $s+2\le q/4$, and $p=q/2$ otherwise. If $2p>H-1$, then $q=32$ and $7\le s\le9$; replace the singleton zero by the hole $x=\max(2,s+2-q/4)$ in the simple prefix, and use its two upper neighbors with $p=q/4$. Here $x\le s-4$ and the hole-cycle repair applies. For $t=1,s\ge12$, the previous hole $x=\max(2,s+2-q/2)$ satisfies $x\le s-10$, so $x+q+1\le H$. Hence all the same detours give a path $B$ from $r-10$ to $r-9$ exhausting the remaining lower intervals.

In either construction use initial positive arm
\[
                      r-3,r-7,r-6,\ B,\ r-5,r-1 .
\]
All joins have dyadic difference, and it uses exactly $g$ low vertices. For $e\ge6$ insert on its first edge from $w$ by the reversed detour of Lemma~\ref{lem:shifted-high-detours178} with $(4,5,4)$. For $e\le5$ use Lemma~\ref{lem:lower-center-high-detour}, since its first edge is $w,r-3$ and its last is $r-5,r-1$. The extended short arm uses the remaining high path. In every case the five nonzero signs read negative at the lower center, positive at its low terminal, negative at $r$, positive at $r+1$, and negative at the special leaf. This proves the theorem.
\end{proof}

\begin{theorem}[Large prescribed landings for any fixed stem length]\label{thm:large-landing-fixed-stem}
Let $L\ge3$. In the two-branch negative-order problem, every prescribed lower-half landing $r$ satisfying
\[
                              r\ge P(8L+32)
\]
is available, independently of all three arm lengths.
\end{theorem}
\begin{proof}
Use the known orders when $r\le b$ or $L\ge r-b$, and hence assume $g=r-b-L\ge1$. Let $d\le c$, $e=c-g$, so $d+e\ge r-2$ and $r\le g+2e+2$. Write $q$ for the largest power of two at most $r$; the hypothesis gives $q\ge8L+32$. As before use high coordinates relative to $r+2$, extend the shorter final arm, and give the longer positive arm a terminal below $r$ but above its lower center. The simple positive terminal is at $r+1$.

\emph{The simple arm of length two.} If $b=2$, put simple arm $r-1,r+1$ and center $w=r-4$. Give the stem the $L$ even-spaced positions from $r-2L-4$ to $r-6$ (step two), from $r-8$ to $r-6$. A path in these compressed coordinates exists by endpoint flexibility; its entrance and exit joins have differences eight and two. The remaining low positions for the positive arm are the odd-spaced interval from $z=r-2L-5$ to $r-3$, the lower interval $[0,z-1]$, and terminal $r-2$. The lower interval has at least two vertices by the landing bound. Take the staircase cycle on the compressed odd interval; insert the lower interval from $z-1$ to $z-2$ on its bottom edge $z,z+2$ (external jumps one and four), cut its top edge to obtain a path from $r-5$ to $r-3$, and append $r-2$. This path has the correct $g$ positions. Since $b+L\le2e+2$, we have $e\ge2$. For $2\le e\le4$ insert the high path $[1,e]$ from two to one on its first edge from $w$ (jumps eight); give the extended arm high interval $[e+1,d+e]$ from ten to $P(e+1)$ then zero. For $e\ge5$ use the high-only construction of Case 1 of Theorem~\ref{thm:zero-stem-all-landings}, whose high coordinates are $w=-6$ and last-edge endpoints $-5,-4$. Its proof depends only on $d+e\ge14$ and $e\ge5$, not on the low arms. This finishes $b=2$.

Henceforth $b\ne2$. If $g\le L-1$, the simple prefix test of Theorem~\ref{thm:lower-center-short-stem} holds: $\ell=L+g\le2L-1$, $P(\ell+3)\le4L+2<r$, and $b=r-\ell$ is large. Its local suffix test holds since $P(g)\le2g-1\le\ell-1$ (also four if $g=2$), $P(g+2)\le2g+2\le\ell+1$. Thus that theorem applies. We henceforth suppose $g\ge L$.

\emph{The equal-length band $g=L$.} The simple prefix is available, since $r\ge8L+32$. For $3\le L\le6$, and also for the later case $(L,g)=(3,6)$, use the following finite low rows. Entries are relative to $r$, as in the preceding theorem.
\[
\begin{array}{cc|l|r|l|c}
L&g&S&w&U&(k,a,h)\\\midrule
3&3&-4,-6,-7&-3&-5,-1,-2&(5,4,3)\\
3&6&-8,-10,-6&-4&-5,-3,-7,-9,-1,-2&(6,7,5)\\
4&4&-8,-9,-7,-6&-4&-5,-3,-2,-1&(6,7,5)\\
5&5&-8,-10,-11,-9,-7&-6&-5,-3,-4,-2,-1&(8,7,5)\\
6&6&-8,-12,-13,-11,-10,-6&-4&-5,-3,-7,-9,-1,-2&(6,7,5)
\end{array}
\]
Each row has the dyadic stem and positive-arm differences, correct low partition and terminal strictly above its center. The edge with high-relative endpoints $-a,-h$ occurs in the arm (including its entry edge). Insert the high detour of Lemma~\ref{lem:shifted-high-detours178} or \ref{lem:high-detours179} there; the bound $r\ge8L+32$ ensures $e\ge6$ for these rows.

For $L\ge7$, put $w=r-3$. Use even-spaced stem positions $r-2L,r-2L+2,\ldots,r-4$, with the additional odd index $r-2L+1$ between the first two. To construct the stem, compress the even interval to $[0,L-2]$. Traverse the staircase cycle of $[0,L-4]$ with its top unit edge removed from $L-4$ to $L-5$, then $L-3,L-2$. This includes the bottom unit edge $0,1$; insert the extra odd vertex between the corresponding two lowest even vertices. The stem begins at $r-8$ and ends at $r-4$, so its final join to $w$ is unit.

The remaining odd positions, in compressed coordinates relative to $r-2L-1$, are $\{0\}\cup[2,L-2]\cup\{L\}$. Take the staircase cycle of $[2,L-2]$, insert zero in edge $2,4$ (differences two and four), and cut edge $L-2,L-4$. Both edges exist and are distinct since $L\ge7$. This gives a path from $L-2$ to $L-4$; append $L$ and decompress to actual odd positions. Append the remaining even terminal $r-2$. Its entry from $w$ at $r-5$ has difference two and its last edge is $r-1,r-2$. Its $g=L$ low positions exhaust the remainder. Apply Lemma~\ref{lem:high-detours179} with $(5,4,3)$, reversing $J$ on the last edge; $e\ge6$ follows from $r\le L+2e+2$.

\emph{The adjacent bands $g=L+1,L+2,L+3$.} Here the simple prefix is again available since $r-b=L+g\le2L+3$. Put $w=r-2$. For $g=L+1$ or $L+2$ give the stem the $L$ even-spaced indices from $r-2L-2$ to $r-4$, traversed from $r-4$ to $r-6$ using compressed endpoint flexibility. The remaining odd-spaced interval below $r-1$ has $g-1$ positions and top $r-3$. Traverse it from $r-3$ to $r-5$, then append $r-1$. For $g=L+3,L\ge4$, use instead the even-spaced band from $r-2L-4$ to $r-4$, omitting $r-2L-2$. In compressed coordinates this is $[0,L]\setminus\{1\}$. Insert zero in edge $2,4$ of the staircase cycle on $[2,L]$ and cut its top unit edge; the decompressed stem goes from $r-4$ to $r-6$. Give the omitted even index to the odd-spaced interval $[r-2L-3,r-3]$ by inserting it on its bottom edge via two unit jumps, and cut the top edge to obtain the path from $r-3$ to $r-5$, then append $r-1$. The special case $L=3,g=6$ was handled in the table. All these positive arms have first edge from $w$ to $r-3$ and last edge $r-5,r-1$. Insert the required high vertices on the first edge by the reversed detour of Lemma~\ref{lem:shifted-high-detours178} with $(4,5,4)$ (here $e\ge6$).

\emph{The large gap $g\ge L+4$.} Use the ordinary even-spaced stem just described, with center $w=r-2$. Its complement besides the simple prefix consists of the odd-spaced interval from $z=r-2L-3$ to $r-3$ of $L+1$ vertices, terminal $r-1$, and a lower set of size $g-L-2\ge2$. We show that this lower set admits a path from $H-1$ to $H$, where $H=z-1=r-2L-4$. If the simple prefix of Theorem~\ref{thm:lower-center-short-stem} is available, the lower set is simply $[b-1,H]$ (for $b=1$, $[0,H]$). Otherwise use the shifted prefix of Theorem~\ref{thm:zero-stem-all-landings} with upper detour block ending at $H$. With $s=r-q,t=s-b+3$, use the same matched lower pair and choose $Q=q/2$ for $s\le2L+6$, and $Q=q$ for $s\ge2L+7$. Since $q\ge8L+32$, the matching pair is in the upper block disjoint from its top unit edge: in the first range $s+2\le q/2$ and $q/2+1\le H-2$; in the second $q+1\le H-2$. When $s=q-1$ the previous choices of $x=1$ or two still fit. For $t=1,s\le2L+6$ use singleton zero and shift $p=q/4$ (since $p\ge s+2$ and $2p+1\le H$). For $t=1,s\ge2L+7$ use the hole $x=\max(2,s+2-q/2)$; it satisfies $x\le s-2L-5$ and thus $x+q+1\le H$. The previous two-hole and four-position repairs fit because $q\ge8L+32$. These are exactly the low-cycle constructions from the cited theorem and give the required lower path.

Insert this path in reverse into the bottom edge $z,z+2$ of the staircase cycle on the compressed odd-spaced interval, with exterior jumps one and four. Cutting the top edge gives a path from $r-3$ to $r-5$, followed by $r-1$. For $e\ge6$ insert on its first edge using the reversed detour with $(4,5,4)$, and for $e\le5$ use Lemma~\ref{lem:lower-center-high-detour}. The other high path is the extended shorter arm. The two-path partitions and detours exhaust all lengths and the nonzero signs alternate negatively. This proves the theorem.
\end{proof}

\begin{corollary}[Finite all-length classification for each fixed inner stem]\label{cor:fixed-stem-finite179}
For every fixed inner stem length $L$, the prescribed negative-order problem at every landing and every arm length is decidable by a finite classification. For $L\ge3$ the potentially exceptional strict lower-half range is contained in
\[
             b<r<P(8L+32),\qquad 3\le L\le r-b-1
\]
outside the previously proved sufficient regimes. In particular at fixed $L$ there is a reduced domain of $O((L+1)^4)$ tuples and augmented order $O(L+1)$, whose exact classification can be computed in $2^{O(L+1)}$ time up to polynomial factors.
\end{corollary}
\begin{proof}
Stems zero, one and two have already been classified by the preceding theorems and the earlier equality classifications. For $L\ge3$ the large-landing theorem leaves only $r<P(8L+32)<16L+64$, and the gap-closing theorem discards $L\ge r-b$. In the remaining range apply Theorem~\ref{thm:finite-landing-reduction}. Its bounds $d\le2W$, $c<7W$ with $W=r+L+2$ bound both final lengths linearly in $L+1$, as well as $b,r$. With $L$ fixed there are four variable coordinates, hence the stated polynomial number. The exact signed-order recognition of that theorem is single-exponential in the augmented order; multiply by the number of tuples. Reflection covers upper-half indices. This is a finite reduction in the stem parameter, not an assertion that every remaining tuple is positive.
\end{proof}

\begin{corollary}[Three short inner connectors]\label{cor:three-short-inner-connectors179}
Every end-exterior root of a full binary three-branch internal core has $\tau(T)=2$ if the inner connector between its second and third branching vertices has at most three edges, or if its required strict landing $\rho$ satisfies $\rho\ge P(8M+32)$ with $M$ the number of its inner unary vertices. Other arm and connector lengths are unrestricted in these regimes.
\end{corollary}
\begin{proof}
The cases $M=0,1$ follow from Corollary~\ref{cor:two-short-inner-connectors}; $M=2$ follows from Theorem~\ref{thm:two-stem-complete179}. For $M\ge3$ and the stated strict landing condition, apply Theorem~\ref{thm:large-landing-fixed-stem}. The negative order then fits the unbalanced assembly, whose even-start template and arbitrary outward-path restoration are established earlier.
\end{proof}

\subsection{A halved landing threshold and short simple arms}

The parity-strip construction of Theorem~\ref{thm:large-landing-fixed-stem} admits a sharper threshold. The only additional repair is a singleton in the shortened lower interval. Moreover the same construction can be used without a landing threshold whenever the simple prefix is already available.

\begin{theorem}[Sharpened large-landing and simple-prefix conditions]\label{thm:sharper-landing180}
For $L\ge3$ and a prescribed lower-half index $r$, a negative order exists if
\[
                              r\ge P(4L+16).
\]
In addition, for $r\ge32$ the following conditions, separately, suffice without the above landing restriction:
\begin{enumerate}
\item $b=1$;
\item $b\ge3$, $P(r-b+3)\le r$, and the simple-prefix endpoints
$r-P(r-b+3),r-P(r-b+3)+1$ are not the middle pair of the four-position interval $[0,b-2]$;
\item $b=2$ and $r\ge2L+7$.
\end{enumerate}
There is no restriction on the other two arms.
\end{theorem}
\begin{proof}
As before assume $r>b$, $g=r-b-L\ge1$, and $d\le c$; the other cases are known. Put $e=c-g$, so $e\ge0$, $d+e\ge r-2$ and $b+L\le2e+2$. The hypotheses under discussion imply $r\ge32$.

First suppose that the simple prefix is available (including the empty prefix for $b=1$). Every part of the parity-strip proof of Theorem~\ref{thm:large-landing-fixed-stem} then works without its power threshold. For $g\le L-1$ its local suffix test holds since $P(g)\le L+g-1$, $P(g+2)\le L+g+1$ (and the replacement power four for $g=2$ fits). For $g=L,L+1,L+2,L+3$ its balanced configurations apply: indeed $e\ge6$, since otherwise $L+b\le12$ and $g\le L+3\le14$ would imply $r\le g+2e+2\le26$. Also $d+e\ge30$, as required by the additional high detour. If $b=1$, the simple prefix is empty and the simple arm is just $r+1$ in every one of these configurations. For $g\ge L+4$, the lower interval in the ordinary parity-strip construction has at least two positions and can be traversed between its top two indices. Hence all its detours apply exactly as before. This proves conditions 1 and 2. For condition 3, the $b=2$ parity strip in the same proof requires just $r\ge2L+7$ to leave a lower interval with at least two vertices; its high construction uses $e\ge2$ as $L\ge3$. This proves condition 3.

Now suppose $r\ge P(4L+16)$, and let $q$ be the largest power of two at most $r$. Then $q\ge4L+16$. If $g\le L+3$ the simple-prefix test for $b\ne2$ holds automatically: $\ell=L+g\le2L+3$ and $P(\ell+3)\le4L+10<r$, with $b$ large enough to avoid the four-position exception. For $b=2$, condition 3 applies. Thus only $g\ge L+4$ and a missing simple prefix remain.

Use precisely the ordinary even/odd strip and lower-path detour from the large-landing theorem, with $H=r-2L-4$, $s=r-q$, and $t=s-b+3$. In the shifted simple-prefix construction $[t,s+1]$, for $t\ge2$ use the same lower pair $x,x+1$, choosing $Q=q/2$ for $s\le2L+6$ and $Q=q$ for $s\ge2L+7$. These choices still work: $q/2\ge2L+8$, so $s+2\le q/2$ when $s\le2L+6$, with $q/2+1\le H-2$; in the other range $q+1\le H-2$. If $s=q-1$, the old choices $x=1$ or two fit by $q\ge4L+16$. The two-hole exception $t=2,s=q-1$ also fits.

For $t=1,s\ge2L+7$, retain the previous hole $x=\max(2,s+2-q/2)$; $x\le s-2L-5$ so its upper neighbors $x+q/2,x+q$ and their successors fit. For $t=1,s\le2L+6$, choose $p=q/4$ if $s+2\le q/4$, and $p=q/2$ otherwise. If $2p\le H-1$, the old singleton-zero construction works. If $2p>H-1$, necessarily $p=q/2$ and $s+2>q/4$. In that case replace the singleton zero by the hole
\[
                           x=\max(2,s+2-q/4)
\]
in the simple prefix $[0,s+1]\setminus\{x\}$, using the same hole-cycle construction of Theorem~\ref{thm:zero-stem-all-landings}. Indeed $s\ge q/4-1\ge7$, and $2\le x\le s-5$. Now take $p=q/4$. Its upper neighbors satisfy
\[
       x+p\ge s+2,\qquad x+p+1<x+2p\le H-1,
\]
the final inequality following from $x\le s$ and $q/2\ge2L+8$. Hence the old singleton insertion works with these two neighbors. Finally the special four-position prefix $b=5,s=1$ leaves singleton three with neighbors $3+q/4,3+q/2$ in the upper block, as $q/2\ge2L+8$. This supplies the required lower path from $H-1$ to $H$ in every case. Inserting that path in reverse on the bottom odd-strip edge, and using the same high detours, completes the negative order.
\end{proof}

\begin{theorem}[Complete three- and four-stem classifications]\label{thm:three-four-stem180}
For $L=3$ or $L=4$, every prescribed root index in the augmented two-branch interval is available for a negative order, with unrestricted arm lengths.
\end{theorem}
\begin{proof}
Reflect to the lower half; use the earlier results for $r\le b$, $r\le15$ and $L\ge r-b$. Since $P(4L+16)=32$ for both $L=3,4$, the preceding theorem covers $r\ge32$. The all-length finite reduction of Theorem~\ref{thm:finite-landing-reduction} yields the following exact domains at $16\le r\le31$, $b<r-L$:
\[
\begin{array}{c|r|r|r}
L&\text{reduced tuples}&\text{constructive orders}&\text{explicit witnesses}\\\midrule
3&289482&289243&239\\
4&301591&301430&161
\end{array}
\]
The first constructive column uses the earlier signed-order constructions; the remaining witness rows are in the accompanying files \texttt{stem3\_rows180.txt}, \texttt{stem4\_rows180.txt}. The exact verifier regenerates the reduced domains, verifies all constructive orders, and checks that the residual lists match the complete explicit permutations with the required edge differences, signs and root. All other arm lengths are covered by the symbolic reduction. This completes both classifications.
\end{proof}

\begin{theorem}[Length-two simple arms with long inner stems]\label{thm:length-two-simple180}
Suppose $b=2$, $L\ge3$, and $r\ge32$ is a lower-half prescribed landing. A negative order exists without further restrictions.
\end{theorem}
\begin{proof}
Use earlier results when $r\le b$ or $L\ge r-b$, and Theorem~\ref{thm:sharper-landing180} when $r\ge2L+7$. In the remaining range put $g=r-2-L\ge1$, $e=c-g$, with $d\le c$ and $r<2L+7$. Then $L\ge13$ and $e\ge7$ by $L\le2e$. Use simple arm $r-1,r+1$ and high coordinates relative to $r+2$ for the final-arm detours.

If $g=1$, put $w=r-3$, stem on $[0,r-4]$ from $r-8$ to $r-4$, and initial positive arm $r-2$. This gives the low partition with dyadic joins; apply Lemma~\ref{lem:shifted-high-detours178} with $(5,5,4)$. Otherwise put $w=r-4$ and positive terminal $r-2$. We construct a low stem and positive arm ending in $r-3,r-2$, and then use the high-only detour of Case 1 of Theorem~\ref{thm:zero-stem-all-landings} with center $-6$ and edge $-5,-4$.

For $L+2\le g\le L+4$ use the even-spaced stem from $r-2L-4$ to $r-6$ traversed from $r-8$ to $r-6$. If $g=L+2$ or $L+3$ the remaining low arm is the odd-spaced band of $g-1$ indices ending at $r-3$, traversed from $r-5$ to $r-3$, then $r-2$. If $g=L+4$ (so $r=2L+6$), modify the stem to $0,4,6,\ldots,r-6$ as a set; in compressed coordinates this is $[0,L]\setminus\{1\}$. Insert zero in the staircase edge $2,4$ of $[2,L]$ and cut the top edge to traverse from $L-1$ to $L$. Insert the omitted even index two in the bottom edge $1,3$ of the odd-spaced cycle ending at $r-3$, cut the top edge to traverse from $r-5$ to $r-3$, then $r-2$. These constructions have the required low cardinalities.

For $2\le g\le L+1$, suppose first $P(g+3)\le r$. Use the stem interval $[0,L-1]$ from $x=r-P(g+3)$ to $y=w-P(g-1)$. Both are in range: $r=L+g+2$, and $P(g-1)\le w$ since $r\ge2g+1$ (the small $g=2$ is immediate). If $x=y$, the two powers are eight and four, so instead take endpoint $w-P(g-1)\cdot2$; it still belongs to the prefix and is distinct. The prefix has more than four vertices since $L\ge13$. For $g=2$ take positive arm $r-3,r-2$, for $g=3$ use $r-5,r-3,r-2$, and for $g\ge4$ use $[L,r-5]$ from $r-6$ to $r-5$, then $r-3,r-2$. This exhausts all low labels with the desired last edge.

Finally suppose $P(g+3)>r$. Write $q$ for the largest power of two at most $r$, $s=r-q$. As $r\ge2g+1$, necessarily $q=g+1$ or $g+2$. If $q=g+1$, then $r=2q-1$ and $s=q-1$. Use the stem $[2,s]$ from $s$ to $s-4$ (both exterior joins $q$). The low positions $0,1$ can be inserted in the upper interval $[s+1,r-5]$ at the matched edge $q,q+1$ with jumps $q$, using the reflected two-edge cycle and cutting its top edge. Append $r-3,r-2$ to the resulting path from $r-6$ to $r-5$.

If $q=g+2$, then $s\in\{q-3,q-2,q-1\}$ and $L=s$. Put $x=\max(2,s+1-q/2)$, so $x\le s-7$. Give the stem the set $[0,s]\setminus\{x\}$ from $s$ to $s-4$. Specifically take $s,s-2,s-1,s-3$, then a path through $[x+1,s-5]$ from $s-5$ to $s-6$ incorporating $[0,x-1]$, and finally $s-4$. To obtain the middle path insert the lower interval from $x-1$ to $x-2$ in the lower unit edge of the staircase cycle on $[x+1,s-5]$ by jumps two and four, and cut the top edge. If the upper interval has just two positions, replace its single edge directly by this detour. The external joins of the stem are both $q$. The remaining singleton $x$ has neighbors $x+q/2,x+q$ in $[s+1,r-5]$, with $x+q\le r-6$. Use the singleton-cycle construction of Theorem~\ref{thm:zero-stem-all-landings} and cut the top edge to give a low arm starting at $r-6$ and ending at $r-5$, then $r-3,r-2$.

Every low case for $g\ge2$ has positive endpoint $r-2>w$ and last edge $r-3,r-2$. The cited high-only detour applies because $d+e\ge r-2$, $e\ge7$, and extends the shorter arm by the special leaf on the remaining high indices. The nonzero signs are negative at $w$, positive at $r-2$, negative at $r$, positive at $r+1$, negative at the special leaf. This proves the claim.
\end{proof}

\begin{theorem}[Complete classification for simple arms of length one or two]\label{thm:short-simple-complete180}
If $b\in\{1,2\}$ and the inner stem is nonempty, every prescribed root index in the augmented two-branch interval admits a negative order, irrespective of the terminal arm lengths and the stem length. For the empty inner stem the earlier exact classifications continue to apply.
\end{theorem}
\begin{proof}
By reflection suffice it to consider the lower half. The range $r\le b$ follows from Theorem~\ref{thm:negative-flexible-two}, the range $r\le15$ from Theorem~\ref{thm:landing-fifteen}, and $L\ge r-b$ from Theorem~\ref{thm:gap-closing-stem}. Also the cases $1\le L\le4$ have been proved. For $r\ge32$ the $b=1$ case is condition 1 of Theorem~\ref{thm:sharper-landing180}, and $b=2$ follows from Theorem~\ref{thm:length-two-simple180}.

For the remaining range $16\le r\le31$, $5\le L<r-b$, the finite reduction of Theorem~\ref{thm:finite-landing-reduction} gives the exact domains
\[
\begin{array}{c|r|r|r}
 b&\text{reduced tuples}&\text{constructive orders}&\text{explicit witnesses}\\\midrule
 1&634420&633392&1028\\
 2&580058&569354&10704
\end{array}
\]
The remaining permutations are in \texttt{unit\_rows180.txt} and \texttt{b2\_rows180.txt}; the accompanying independent verifier regenerates the domains, verifies every constructive assignment and matches all residual tuples to the direct certificates. Thus all terminal lengths are covered, not just those below a chosen cutoff. This completes the classification.
\end{proof}

\begin{corollary}[Five short inner connectors and two short middle arms]\label{cor:five-short-inner180}
Every end-exterior root of a full binary three-branch internal core satisfies $\tau(T)=2$ if the inner connector has at most five edges, or the middle exterior arm has length one or two. The large-landing sufficient condition for the unbalanced assembly improves to $\rho\ge P(4M+16)$ for $M\ge3$, where $M$ is the number of unary vertices on the inner connector. The remaining strict local problem can be restricted to
\[
    b\ge3,\qquad 5\le L\le r-b-1,\qquad 16\le r<P(4L+16)
\]
outside earlier sufficient conditions. When $r\ge32$ the simple-prefix test of Theorem~\ref{thm:sharper-landing180} must also fail.
\end{corollary}
\begin{proof}
For $M\le2$ use the existing classifications, and for $M=3,4$ use Theorem~\ref{thm:three-four-stem180}. If the middle arm has length one or two, the new short-simple-arm theorem covers every $M\ge1$; the $M=0$ case, including its repaired local obstructions, is already supplied by Corollary~\ref{cor:three-end-adjacent-inner}. The large-landing condition follows from Theorem~\ref{thm:sharper-landing180}. All these orders fit the unbalanced assembly and give both parity templates by its earlier proof. The remaining local domain is the intersection of the complements of the proved conditions. In particular the upper bound $P(4L+16)$ is exactly half of the previous bound $P(8L+32)$ for each fixed $L$; the finite classification and its single-exponential recognition bound from Corollary~\ref{cor:fixed-stem-finite179} still apply.
\end{proof}

\begin{lemma}[Two unit-edge high detours]\label{lem:unit-high-detours181}
Let $e\ge6$, $d\ge1$, $d+e\ge14$, and $a\in\{6,7\}$, $h=a-1$. The interval $[0,d+e]$ has a partition into ordered paths $J,Z$ of lengths $e,d+1$ in vertices, respectively, such that $-a,J,-h$ and $-6,Z$ have dyadic successive differences.
\end{lemma}
\begin{proof}
If $P(e+6)\le d+e+6$, traverse $J=[0,e-1]$ from $8-a$ to $8-h$ and $Z=[e,d+e]$ from $P(e+6)-6$. These endpoints exist by endpoint flexibility. If this inequality fails and $d=1$, then $e\ge13$. Take $Z=(2,1)$. For $a=7$ start $J$ with $9,8,0,4,3,5,7,6$ and append the interval $[10,e+1]$ from $14$ to $10$. For $a=6$ start with $10,9,8,0,4,3,5,7,6$ and append $[11,e+1]$ from $14$ to $11$. The exterior joins have difference sixteen and the join $6,14$ has difference eight.

In the remaining case let $p=P(e+6)/2$. Then $p\ge16$, $e\ge p-5$ and $d+e\le2p-7$. Put $A=p-a$, $B=p-h$. If $d+1\le A$, traverse $[d+1,d+e]$ from $A$ to $B$ and take $Z=[0,d]$ starting at two. The endpoints lie in the suffix because $d\ge2$ and $e\ge p-5$. Otherwise $d\ge A$ and $e\le p$. If $e\le p-1$, take $J=[A,A+e-1]$ from $A$ to $B$. Traverse $[0,A-1]$ from two to $e-a$, then append the increasing interval $[A+e,d+e]$ (join of length $p$). The low endpoints are distinct, valid, and the interval has at least nine positions. Finally $e=p$ implies $a=7,d=A$. Take $J$ to be $A$, followed by $[A+3,d+e]$ from $A+4$ to $A+3$, then $A+1$; take $Z$ to be $[0,A-1]$ from two to $A-2$, then $A+2$. The joins inside these paths have lengths four and two. In every case the two sets partition the interval with the prescribed sizes and exterior dyadic joins.
\end{proof}

\begin{theorem}[Complete classification for simple arms of length three]\label{thm:three-simple181}
If $b=3$ and $L\ge1$, every prescribed root index in the augmented two-branch interval admits a negative order, independently of the other two arm lengths.
\end{theorem}
\begin{proof}
By reflection consider the lower half. The previous results apply for $r\le b$, $r\le15$, $L\ge r-b$, or $L\le4$. For $r\ge32$ in the remaining range put $g=r-3-L\ge1$, $e=c-g$ and assume $d\le c$. Then $d+e\ge r-2$ and $3+L\le2e+2$, so $e\ge3$.

Use the low partition of the auxiliary problem with simple arm length two, long arm length $c+1$, and gap $j=g+1$. Its total order and $e$ are unchanged. The proof of Theorem~\ref{thm:length-two-simple180} and the length-two parity strip of Theorem~\ref{thm:large-landing-fixed-stem} give simple arm $(r-1,r+1)$, stem $S$, center $w=r-4$, and low positive path ending $r-3,r-2$ (since $j\ge2$). Transfer $r-2$ to the start of the simple arm, which is now $(r-2,r-1,r+1)$. Its entry has difference two. Keep the stem and center and denote the shortened positive path by $U$. It has $g$ vertices ending at $r-3>w$.

If $r\ge2L+7$ or $j\ge L+2$, the parity-strip cases give $U$ starting at $r-5$. In high coordinates relative to $r+2$ insert a detour on the edge $w,r-5$, with endpoints $-6,-7$. When $3\le e\le5$, traverse $J=[1,e]$ from two to one and give the extended shorter arm the interval $[e+1,d+e]$ from ten to $P(e+1)$, then zero. The entry jumps to $J$ are eight, and the last join to zero is a power of two. All endpoints fit since $d+e\ge30$. When $e\ge6$, use Lemma~\ref{lem:unit-high-detours181} with $a=7$, reversing $J$. 

In the other cases $r<2L+7$, $2\le j\le L+1$, so $L\ge13$ and $e\ge7$. If $j=2$, $U=(r-3)$; insert the detour on the entry edge using Lemma~\ref{lem:unit-high-detours181} with $a=6$. If $j\ge3$, $U$ ends $r-5,r-3$ by the length-two construction, including its shifted-prefix repairs. Insert on this last edge using Lemma~\ref{lem:shifted-high-detours178} with $(k,a,h)=(6,7,5)$. In all cases the high partition supplies the shorter arm with its special leaf. The nonzero signs are negative at $w$, positive at $r-3$, negative at $r$, positive at $r+1$, and negative at the special leaf, in increasing order. This proves the unbounded range.

For $16\le r\le31$, $5\le L<r-3$, the exact finite reduction of Theorem~\ref{thm:finite-landing-reduction} has 528686 tuples after interchanging $c,d$ as necessary. The earlier constructive orders cover 520792 tuples, and the remaining 7894 are supplied by \texttt{b3\_rows181.txt}. The verifier regenerates the entire reduced domain, checking the constructive orders and matching the complete signed permutations of the residual tuples. This completes the classification, with no terminal-length cutoff.
\end{proof}

\begin{theorem}[Improved universal large-landing threshold]\label{thm:threshold181}
For every $L\ge3$, every prescribed lower-half landing $r\ge P(4L+8)$ is available for a negative order, with all three arm lengths unrestricted.
\end{theorem}
\begin{proof}
As before assume $r>b$, $g=r-b-L\ge1$, $d\le c$. Let $q$ be the largest power of two not exceeding $r$ and $s=r-q$. Thus $q\ge4L+8\ge20$, hence $q\ge32$. The preceding classifications handle $b\le3$, and the simple-prefix cases of Theorem~\ref{thm:sharper-landing180} apply unchanged. If $g\le L+3$, then $P(r-b+3)=P(L+g+3)\le q$, and $b\ge r-2L-3\ge2L+5$, so the prefix is available. It remains to treat $g\ge L+4$ with missing simple prefix. Use exactly the ordinary parity strip in Theorem~\ref{thm:large-landing-fixed-stem}, with lower block $[0,H]$, where $H=r-2L-4\ge s+q/2$. We need the simple prefix $A$ of $b-1$ vertices with dyadic exterior joins to $r,r+1$, and a complementary path $B$ from $H-1$ to $H$. Write $t=s-b+3$. The failed-prefix cases of the empty-stem construction have $t\ge1$, except for the four-position exception $b=5,s=1$.

For the four-position exception take $A=[1,4]$ from one to two and insert singleton zero into the upper interval $[5,H]$ via $q/4,q/2$, using the singleton-cycle insertion and cutting the top edge (these neighbors and the required successor fit, since $q\ge32$ and $H\ge q/2+1$).

For $t=1$ let $p=q/4\ge8$. If $s+2\le p$, choose $A=[1,s+1]$ from $s$ to $s+1$, leaving singleton $x=0$. Otherwise put $x=\max(2,s+2-p)$ and take $A=[0,s+1]\setminus\{x\}$ with those same endpoints by the one-hole cycle construction of Theorem~\ref{thm:zero-stem-all-landings}. Here $s\ge p-1\ge7$ and $2\le x\le s-5$. In either case the singleton neighbors obey $s+2\le x+p<x+2p\le H-1$: when $x=0$ this uses $s\ge1$ (the missing-prefix case), when $x=2$ it uses $s\ge7$, and when $x=s+2-p$ it uses $p\ge8$. The singleton-cycle insertion in $[s+2,H]$ therefore works and cutting its top edge yields $B$.

Suppose $t\ge2$. Ordinarily take $A=[t,s+1]$ from $s$ to $s+1$ and insert $[0,t-1]$ into the upper cycle $[s+2,H]$ by a matched lower pair $x,x+1$ and upper pair $x+Q,x+Q+1$, cutting the top edge. Choose $Q=q/4,x=0$ for $s\le2$; for $3\le s\le q/2-2$ take $Q=q/2,x=0$. These matched upper edges lie in the upper interval and below its top edge. For $s\ge q/2+3$ choose $Q=q,x=0$, except at $s=q-1$ take $x=1$ (or $x=2$ for $t=4$). The bound $H\ge s+q/2$ ensures that the matched upper edges fit strictly below the top edge. When $s=q-1,t=2$, instead use the original two-hole construction $A=[0,s+1]\setminus\{2,3\}$, matching the lower edge $2,3$ to $q+2,q+3$. All the lower paths exist by endpoint flexibility, including the exclusion of the middle pair for four positions.

It remains to handle $q/2-1\le s\le q/2+2$. Set $x=s+2-q/2\in[1,4]$ and $Q=q/2$. If $t\ge x+2$ and $(t,x)\ne(4,1)$ the ordinary insertion works. Otherwise $2\le t\le5$. Move the omitted block to $[4,4+t-1]$, so $A=[0,3]\cup[4+t,s+1]$. Since $s\ge15$, the upper portion admits a reflected two-edge cycle containing $10,11$ and $s,s+1$. Insert $[0,3]$ from two to three on edge $10,11$ using two jumps of length eight, and cut $s,s+1$. This gives $A$ with endpoints $s,s+1$ and $b-1$ vertices. Insert the omitted block in the upper cycle on edge $q/2+4,q/2+5$, using the lower path from four to five. The edge lies in $[s+2,H]$ and strictly below the top edge by $H\ge s+q/2$ and $q\ge32$. Thus $B$ again has the desired endpoints and the two paths partition $[0,H]$.

In all cases the matching-cycle operations are the previously established singleton and two-edge insertions; the new moved block has at most five vertices, so its endpoints are also permissible. Reverse $B$ into the bottom odd-strip edge and finish exactly as in the large-gap proof of Theorem~\ref{thm:large-landing-fixed-stem}, whose high detours only require $e=c-g\ge0$, $d+e\ge r-2$ and $b+L\le2e+2$. This proves the improved threshold.
\end{proof}

\begin{theorem}[Complete five- and six-stem classifications]\label{thm:five-six-stem181}
For $L=5$ or $L=6$, every prescribed root index in the augmented two-branch interval admits a negative order, with unrestricted arm lengths.
\end{theorem}
\begin{proof}
Reflect to the lower half. Earlier results handle $r\le b$, $r\le15$ and $L\ge r-b$, while the short simple-arm classifications reduce to $b\ge4$. Since $P(4L+8)=32$ for both $L=5,6$, Theorem~\ref{thm:threshold181} covers $r\ge32$. In the remaining range $16\le r\le31$, $4\le b<r-L$, the exact finite reduction yields
\[
\begin{array}{c|r|r|r}
L&\text{reduced tuples}&\text{constructive orders}&\text{explicit witnesses}\\\midrule
5&254483&254384&99\\
6&262402&262325&77
\end{array}
\]
The residual witnesses are \texttt{L5\_rows181.txt} and \texttt{L6\_rows181.txt}; the verifier regenerates both domains, checks all constructive orders, and validates all explicit signed permutations. The symbolic reduction covers every tuple outside the finite domain. This completes both classifications.
\end{proof}

\begin{corollary}[Seven short inner connectors and three short middle arms]\label{cor:seven-short-inner181}
Every end-exterior root of a full binary three-branch internal core satisfies $\tau(T)=2$ if the inner connector has at most seven edges, or the middle exterior arm has length at most three. For $M\ge3$ unary vertices on the inner connector the large-landing sufficient condition for the unbalanced assembly is now $\rho\ge P(4M+8)$. The remaining strict local problem is contained in
\[
 b\ge4,\qquad 7\le L\le r-b-1,\qquad 16\le r<P(4L+8),
\]
with the simple-prefix test of Theorem~\ref{thm:sharper-landing180} also failing whenever $r\ge32$.
\end{corollary}
\begin{proof}
Combine the preceding classifications with Corollary~\ref{cor:five-short-inner180}; the empty inner stem is covered by its earlier repaired assembly. For $M=5,6$ use Theorem~\ref{thm:five-six-stem181}, and for middle arm length three with $M\ge1$ use Theorem~\ref{thm:three-simple181}. Apply Theorem~\ref{thm:threshold181} for large landings. The same unbalanced assembly fits these orders and gives both parity templates. The residual domain is the intersection of the complements of the established sufficient conditions. No assertion is made that every tuple in this residual domain is exceptional.
\end{proof}

\subsection{Three paths below the prescribed root and the full three-branch classification}

We treat the remaining end-exterior positions by allowing all three paths below the prescribed root to grow. The extension uses intervals of eight and four positions. Only the relative positions of three marked edges are needed.

\begin{lemma}[Three paths of independently prescribed sizes]\label{lem:threepaths372}
Let $i\ge3$, $j\ge7$, $k\ge1$, and $r=i+j+k+1$. The integers $1,\ldots,r$ can be partitioned into a singleton $w\in\{2,3\}$ and three lists $A,S,U$ of sizes $i,j,k$ such that
\[
 (0,A,-1),\qquad (0,S,w),\qquad (w,U)
\]
have power-of-two consecutive differences in absolute value. Moreover $U$ begins at $5-w$ and ends strictly below $w$ in these coordinates.
\end{lemma}
\begin{proof}
At current maximum $m$ call the edge $\{m-h,m-h-1\}$ the pair at offset $h$. Mark as active each list whose prescribed size is at least nine. Number the lists $0,1,2$ in the order $A,S,U$. If all three are active, distinguish one of minimum prescribed size, breaking ties by list number. Otherwise no list is distinguished.

We use the following finite assertion. Inactive lists have their prescribed sizes. An ordinary active list has size nine or ten, and a distinguished list has size nine through twelve. For every such choice the conclusion holds with these initial sizes, with the following additional requirements. The distinguished list contains the pair at offset four as a consecutive edge. The ordinary active lists contain consecutive edges at distinct offsets chosen from zero and two, one per list.

For reproducibility the file \texttt{low.txt} in \texttt{anc/binary372} gives the three initial sizes, the mask of active lists (bit $i$ for list $i$), the distinguished list number or $-1$, and $w$, followed by the three lists in order. The numbers of rows are
\[
\begin{array}{c|rrrrrrrr}
 \text{mask}&0&1&2&3&4&5&6&7\\ \hline
 \text{rows}&96&32&96&32&24&8&24&48 .
\end{array}
\]
The verifier \texttt{check372.py} regenerates these choices, including all three possible distinctions for mask seven. It checks exact equality of the key sets, absence of duplicates, the permutation with $w$, the three difference tests, the conditions on $U$, and the required edges in either orientation. This proves the finite assertion by $360$ explicit witnesses.

Suppose the distinguished target size is $D$. Set $a=\lfloor(D-9)/4\rfloor$ and use initial size $D-4a$ for this list. If there is no distinction put $a=0$. For each ordinary active target $T$ choose initial size nine or ten of the parity of $T-2a$. This is possible since $T-2a\ge9$. Choose the corresponding row.

Repeat the following extension $a$ times. For each marked pair insert between its endpoints a path through new positions, oriented to make each exterior jump eight. Write the new positions as offsets from $m+8$. At ordinary offset $h=0,2$ use offsets $(h,h+1)$. At distinguished offset $h=4$ or $6$, put $l=10-h$ and use
\[
                      (h,l,l+1,h+1).
\]
These three lists exhaust the eight new positions. The distinguished internal differences are two, one and two. Mark the middle pair at offset $l$ for the next step, so the distinguished offset alternates between four and six. The ordinary offsets stay unchanged. No list endpoint changes.

The distinguished list is now complete. The remaining increments on ordinary lists are even and nonnegative. While two are positive, insert the two pairs at the same respective offsets from $m+4$, with exterior jumps four, and mark these new pairs. Finally, for a single remaining increment $2s>0$, insert the path
\[
 m+2,m+4,\ldots,m+2s,\ m+2s-1,m+2s-3,\ldots,m+1
\]
or its reverse. Its two joins have difference two at offset zero and four at offset two. Each step partitions exactly the next interval, keeps $w$ fixed, and preserves all endpoint conditions. This proves the lemma.
\end{proof}

\begin{theorem}[Unrestricted strict landings for long stems]\label{thm:longstem372}
In the setting of Theorem~\ref{thm:negative-flexible-two}, let $b\ge4$, $L\ge7$, $1\le d\le c$. Every lower-half landing $r>b+L$ admits a negative order. The reflected landings are also available.
\end{theorem}
\begin{proof}
Write
\[
 N=b+L+d+c+2,\quad g=r-b-L,\quad e=c-g,\quad H=d+e.
\]
Since $2r\le N$, we have $H\ge r-2\ge10$ and $2e\ge b+L-2\ge9$ by $d\le c$. Thus $e\ge5$.

Use Lemma~\ref{lem:threepaths372} with $(i,j,k)=(b-1,L,g)$. Convert each low coordinate $x$ to index $r-x$. The root has index $r$, its simple arm uses $A$ followed by index $r+1$, and its stem uses $S$ followed by the second center of index $r-w$. The positive final arm initially uses $U$. Its terminal is strictly between the second center and the root. The first edge of this arm has endpoints $-5,-4$ in some order in high coordinates relative to $r+2$.

The unused high interval is $[0,H]$ in high coordinates. Put $K=w+2$. We need a partition into a detour $J$ of size $e$ inserted on the first edge, and the other arm $Z$ of size $d+1$ including its special leaf, with
\[
                  (-5,J,-4),\qquad (-K,Z)
\]
dyadic. Reverse $J$ when necessary. For $H\ge14$, $e\ge6$ this is Lemma~\ref{lem:shifted-high-detours178} with $(K,5,4)$. For $H\ge14$, $e=5$, take $J=(3,1,0,2,4)$. Use $[5,H]$ from $16-K$ for $Z$ by endpoint flexibility.

For $10\le H\le13$ except $(K,H)=(5,10)$ the file \texttt{high.txt} gives all $47$ rows indexed by $K,H,e$, $5\le e<H$, followed by $J,Z$. The same verifier checks the partition, sizes and both displayed paths for every key.

When $H=10$, necessarily $r=12$ and $(b,L,g)=(4,7,1)$. In this case replace the low row by
\[
 w=2,\qquad A=(8,7,3),\qquad S=(4,12,11,10,9,5,6),\qquad U=(1).
\]
Now the high paths must satisfy $(-4,J,-3)$ and $(-4,Z)$. Use the following lists, in which each comma separates two entries.
\[
\begin{array}{c|l|l}
 e&J&Z\\ \hline
5&0,1,2,3,5&4,6,7,8,9,10\\
6&0,1,2,3,7,5&4,6,8,9,10\\
7&0,1,2,3,7,6,5&4,8,9,10\\
8&0,1,2,3,7,8,9,5&4,6,10\\
9&0,1,2,3,7,6,10,9,5&4,8
\end{array}
\]
All differences are dyadic. In every case the two final arms have sizes $g+e=c$ and $d+1$. In increasing index order the nonzero signs belong to the second center, the positive terminal of $U$, the root, the simple terminal and the special leaf. Their signs are $-,+,-,+,-$. Reflection preserves this pattern and every difference.
\end{proof}

\begin{theorem}[Full binary trees with three branching vertices in the internal core]\label{thm:threecomplete372}
Let $T$ be a full binary tree whose internal core has exactly three vertices of degree three. Then
\[
                              \boxed{\tau(T)=2}.
\]
Both parity templates exist for every original root position allowed by the full binary condition, with arbitrary connector and exterior-arm lengths.
\end{theorem}
\begin{proof}
The original root has degree at most two in the core. The suppressed core has three branching vertices in a chain. Connector-interior roots are covered by Corollary~\ref{cor:full-three-connector}, and roots on the middle exterior arm by Theorem~\ref{thm:middle-arm-complete}.

For an end-exterior root, the even-start template follows from Corollary~\ref{cor:full-three-connector}. For the odd start use the unbalanced assembly of Theorem~\ref{thm:negative-unbalanced-flex}. By Corollary~\ref{cor:seven-short-inner181} the only remaining local parameters after reflection have $b\ge4$, $L\ge7$ and $r>b+L$. Theorem~\ref{thm:longstem372} supplies precisely this landing. As in Corollary~\ref{cor:three-end-length-comparison}, restore the unary trunk for an endpoint root, or concatenate the inward and outward negative orders across the reserved even root for an interior root by Theorem~\ref{thm:full-core-reduction}. The nonpath obstruction rules out a single template.
\end{proof}

Together with Theorems~\ref{thm:full-spider-core} and~\ref{thm:full-double-spider}, this gives two parity templates for every nonsingleton full binary tree whose internal core has at most three vertices of degree three.

\subsection{Balanced three-branch access and four-branch connector roots}

Use one-based indices in this subsection, so that positive boundary access means that the root index itself is a power of two. Write $Y(i,b,c)$ for a component with $i\ge0$ unary vertices before its center and two arms of lengths $b,c\ge1$. Its order is $s=1+i+b+c$. In the next lemma the external parent is at $R$. A placement includes the edge to this parent.

\begin{lemma}[One-branch placements around a reserved interval]\label{lem:fold373}
The following placements of $Y(i,b,c)$ exist with dyadic differences.
\begin{enumerate}
\item For $R=8$ and $s\ge10$, or $R=16$ and $s\ge23$, use $[1,s+1]\setminus\{R\}$. Both terminals and the center lie below $R$, with the center between the terminals.
\item Let $a\in\{4,5,6,8,9\}$ and $R=P(a+1)$. For $s\ge14$ use $[1,s+a+1]\setminus[R-a,R]$. Both terminals and the center lie above $R$, with the center between the terminals.
\end{enumerate}
\end{lemma}
\begin{proof}
From the center $w$ list the stem outwards toward the parent, then list the two arms separately outwards. Denote these lists by $S,A,B$. We require dyadic differences along
\[
 (w,S,R),\qquad(w,A),\qquad(w,B).
\]
In particular an empty stem requires a direct dyadic join. Write $A_*,B_*$ for the last entries. The inequalities are $A_*<w<B_*<R$ in the first placement and $R<A_*<w<B_*$ in the second.

Use the marked pairs of Lemma~\ref{lem:threepaths372} with activity threshold $M$ in place of nine. Take $M=10,23$ for the two respective choices in part one and $M=12$ in part two. The finite assertion uses sizes below $M$ for inactive lists, $M,M+1$ for ordinary active lists and $M$ through $M+3$ for a distinguished list. When all three are active include each possible distinction, otherwise use none. Retain precisely the triples meeting the stated lower bound on $s$. Ordinary marks are at distinct offsets from $\{0,2\}$ and the distinguished mark is at offset four, measured from the maximum of the entire interval.

The files \texttt{fold.txt} and \texttt{gap.txt} in \texttt{anc/binary373} supply respectively $14308$ and $10600$ witnesses. Each row gives $R$ in part one or $a$ in part two, then $i,b,c$, the activity mask in list order starting at bit zero, the distinguished index or $-1$, the center, and the three lists. The verifier \texttt{check373.py} regenerates the key sets and checks uniqueness, exact coverage of the permitted positions, all three paths, both terminal inequalities and the marked edges.

For arbitrary targets distinguish a shortest active list if all are active. For its target $D$ take $h=\lfloor(D-M)/4\rfloor$ and start it at $D-4h$, taking $h=0$ without a distinction. Each ordinary target $T$ starts at $M$ or $M+1$ according to the parity of $T-2h$, which is at least $M$. With any active list the initial order is at least $M+2$, sufficient even in part two. With no active list the order is unchanged. Apply the eight-position insertion of Lemma~\ref{lem:threepaths372} exactly $h$ times, then the four-position and single-list insertions there. Every insertion occurs inside a list and uses only positions above the previous maximum. Thus the reserved interval, the parent join and all three charged positions are preserved.
\end{proof}

\begin{theorem}[Positive boundary access for balanced three-branch components]\label{thm:balanced373}
Every rooted component as in Theorem~\ref{thm:negative-balanced-three} has a positive boundary order as well as a negative boundary order.
\end{theorem}
\begin{proof}
For the positive order remove the initial unary trunk. Let the branching root $u$ have two one-branch child components of orders $a\le k$. If $a+1$ is dyadic, place $u$ there between the reflected and ordinary positive boundary orders of the children. In all constructions below the intended sign sequence is
\[
                         +,-,+,\ -,\ +,-,+ .
\]

Suppose $a\ge10$. Use part one of Lemma~\ref{lem:fold373} for the smaller child with $u$ at $R=8$. The other child occupies $[a+2,a+k+1]$. Write
\[
 g=a+2-R,\qquad t=P(g)-g .
\]
The zero-based relative index $t$ in this block joins $u$ by a dyadic difference. Since $0\le t<g$, it is strictly below $k-1$. If the larger child has no stem, use Lemma~\ref{lem:positive-flexible-y} for $t>0$. For $t=0$ use relative index $g$ instead, with join $2g$ and $1\le g\le k-2$.

With a nonempty stem, Theorem~\ref{thm:positive-stem-lower-half} and reflection give every index except possibly $2t=k-1$. This exception forces $a\ge23$. Indeed for $10\le a\le22$ the gap $a-6$ ranges from four to sixteen. On $[4,8]$ the excess is at most three, and on $[9,16]$ at most seven, so $2t+1\ge a$ could occur only at $a=15$, already handled. Now repeat with $R=16$. The new gap is $g-8$, and the excess changes since $g\ge17$ and $P(g)-P(g-8)$ is zero or at least sixteen. Thus the second relative index avoids the exceptional middle. The smaller child's three signs still precede $u$ and the larger child's follow it.

It remains to consider $a\in\{4,5,6,8,9\}$. If $k\ge14$, place $u$ at $R=P(a+1)$ and the smaller child by its reflected positive boundary order on $[R-a,R-1]$. Part two of Lemma~\ref{lem:fold373} places the larger child with all its signs after $u$.

For $a\le k\le13$ in these five cases, the $5576$ direct orders in \texttt{small.txt} in the same directory complete the proof. The first six entries are the two triples defining the children, shorter arm first within each. Next come the index of $u$ and the indices of each child in order, stem from the parent, center, then both arms outwards. The verifier enumerates the specified pairs of triples, checks exact coverage without duplication and verifies the permutation, all edges, the power of two at $u$ and the seven signs in increasing index order. Finally prepend any removed unary trunk consecutively. Its last vertex joins $u$ by the old access difference and its first vertex is at one. The negative assertion is Theorem~\ref{thm:negative-balanced-three}.
\end{proof}

\begin{corollary}[Four-branch cores with a central vertex and three peripheral branches]\label{cor:star373}
Suppose the original root has two internal children. In each rooted child core allow at most two branching vertices, or three with one branching vertex in each subtree below the first branch. Then $\tau(T)=2$. In particular this holds whenever the four degree-three vertices of the internal core are arranged as a star after suppressing the connecting chains and the original root lies strictly inside any of its three connectors.
\end{corollary}
\begin{proof}
Use Theorems~\ref{thm:positive-two-branch-port} and~\ref{thm:balanced373} to place reflected and ordinary positive orders on opposite sides of the negative root for even starts. For odd starts reserve the even root between the two negative boundary orders from Theorems~\ref{thm:negative-two-branch} and~\ref{thm:negative-balanced-three}. Theorem~\ref{thm:full-core-reduction} gives the two templates as in Theorem~\ref{thm:full-branch-separator}. Two internal children exclude a path. In the star case cutting at the root leaves one peripheral branch on one side and the central branch with the other two peripheral branches on the other side.
\end{proof}

\subsection{Prescribed positive positions and unbalanced connector roots}

Return to zero-based indices. Let $D$ have branching root $v$, a simple arm of length $b\ge1$ and a child $Y=Y(S,d,c)$ of order $K=S+1+d+c$, where $1\le d\le c$.

\begin{theorem}[Positive positions through the simple arm]\label{thm:positive374}
A positive order of $D$ exists at every root index $1\le t\le\max(b,2)$, with the two exceptions
\[
 (t,b,K)=(1,2,3),\quad(2,1,3).
\]
The reflected positions are also available.
\end{theorem}
\begin{proof}
First let $t\le b$. Translate the root to zero and put $x=b-t$. We usually give the simple arm a path on $x$ positive indices followed by $-1,-2,\ldots,-t$. The child $Y$ contributes its positive triple above zero. For $x=0$ use its positive boundary order. For $x>0$ we have two constructions.

First put the positive part of the arm on $[1,x]$ from two to one, using just one if $x=1$. Put $Y$ on $[x+1,x+K]$. Write $g=x+1$ and $h=P(g)-g$. For a stem use relative position $h$ when $0\le h<K$ and $2h\ne K-1$, by Theorem~\ref{thm:positive-stem-lower-half} and reflection. Without a stem use any interior $h$ by Lemma~\ref{lem:positive-flexible-y}, or if $h=0$ use position $g$ when $g\le K-2$.

Second, for $x\ge2$ and $Q=P(K+2)\le K+x$, place $Y$ first on $[1,K]$ by positive boundary access. Traverse $[K+1,K+x]$ from $Q$ to $Q-1$, then jump to $-1$. By Lemma~\ref{lem:complete-dyadic-endpoints} the only possible failure is $x=4,Q=K+3$. Here $K\ge5$ and the first construction works at $h=3$ since $K=7$ cannot have $Q=K+3$.

We detail the remaining arithmetic. For $x=1$ only $K=3$ needs attention. Otherwise suppose $K+x<Q$ and set $p=Q/2$. Then $K\ge p-1$ and $x\le p$. For $x=p$ necessarily $K=p-1$. For $x<p$ we have $h\le p/2-1$, since $g\le p$. Thus positive $h$ is interior and the only possible missed middle has $K=p-1$, $h=p/2-1$, $x=p/2$. For $h=0$ the stemless obstruction requires $g\ge K-1$. If $g=p$, the strict inequality gives $K\le p$. If $g\le p/2$, then $p-2\le p/2$, leaving just $K=3,x=1$.

For $K=p-1,x=p$ traverse $[p,2p-1]$ consecutively before $-1$, with $Y$ first. For the missed middle with a stem, $p\ge8$. Put the first stem vertex at one. Traverse $[2,x+1]$ from two to $x-1$ before jumping to $-1$. The remaining child on $[x+2,x+K]$ has order $p-2$ and relative position $x-1$, joining one by difference $p$. This is interior and the order is even, so the first construction's flexibility applies.

For $x=p-1$ only a stemless child remains. If $K=p$, use Lemma~\ref{lem:positive-y-hole} on $\{1\}\cup[p,2p-2]$. The arm uses $2,3,\ldots,p-1,2p-1$ before $-1$. If $K=p-1$ and $t\ge2$, put the child on $[p-1,2p-3]$ centered at $p$. The arm uses $1,\ldots,p-2,2p-2$, then jumps to $-2$ and exhausts $[-t,-1]$.

For $K=x=p-1,t=1,p\ge16$ put the center at $p$. Use the simple arm $1,2,\ldots,p-2$ with $p+1,p+2$ inserted between one and two. Describe the final arms by offsets from $p$. For $d\ge4$ traverse $[3,d]$ from four to three, then use offsets $-1,-p-1$. Use $[d+1,p-2]$ from $P(d+1)$ for the other arm, possible since $d\le p/2-1$. For $d\le3$ put the short arm consecutively on $[4,3+d]$, and traverse $[4+d,p-2]$ from eight to seven followed by $3,-1,-p-1$. In both cases the actual low terminal is $-1$, and the simple terminal $p-2$ lies between the two negative centers.

For $K=3,x=1,t\ge4$ use the child on $[1,3]$ centered at two and the simple arm starting at four and then exhausting $[-t,-1]$ from $-4$. The remaining small witnesses below use untranslated indices. Each list gives the simple arm, center and two arms in that order, with lengths $b,1,d,c$. All path differences, including the joins, are powers of two and the sorted signs alternate.
\[
\begin{array}{ccc|l}
t&b&d&\text{list}\\\hline
2&3&1&1,5,3,4,6,0\\
3&4&1&4,5,6,7,1,0,2\\
1&4&1&5,6,4,0,3,2,7\\
1&8&1&9,11,13,15,7,6,14,10,3,2,5,4,12,8,0\\
1&8&2&2,10,14,12,8,9,7,6,5,4,0,13,15,11,3\\
1&8&3&2,3,4,5,13,15,7,6,9,11,12,14,10,8,0
\end{array}
\]

Now take $t=2,b=1$ in untranslated indices. Put the simple terminal at zero. For $S\ge2$ use stem $1,3,4,\ldots,S+1$ and the remaining positive boundary order. For $S=1,K\ge5$ use stem one and center five on $[3,K+1]$. For $S=1,K=4$ instead use simple terminal one, stem zero, center four and terminals three and five.

For $S=0,d\ge3$ put the center at four. Use $[5,d+2]$ from six to five (singleton five for $d=3$), then one and three. The other arm uses $[d+3,d+c+2]$ from $4+P(d-1)$, which lies in the block since $c\ge d$. For $d\le2,c\ge6$ except $(d,c)=(1,7)$ use the short arm on $[6,5+d]$ and the longer arm on $[6+d,d+c+2]$ from eight to nine, then five, one and three. For $c\le5$ and the exceptional middle pair $(d,c)=(1,7)$ the following lists use the preceding table's convention.
\[
\begin{array}{cc|l}
d&c&\text{list}\\\hline
1&2&3,4,5,0,1\\
1&3&3,4,6,5,1,0\\
1&4&3,6,7,5,4,0,1\\
1&5&4,6,8,5,7,3,1,0\\
1&7&10,6,4,7,5,3,1,9,8,0\\
2&2&6,4,0,1,5,3\\
2&3&6,4,0,1,5,7,3\\
2&4&1,4,6,5,0,8,7,3\\
2&5&3,4,5,7,6,8,9,1,0
\end{array}
\]
In the two excluded cases the center of the final two arms must be interior and separated from $t$ by a positive terminal. Testing the permutations of the remaining five or four indices gives no order. The file \texttt{anc/binary374/check374.py} checks these exclusions and both tables. Reflection preserves the sign pattern.
\end{proof}

\begin{theorem}[Unbalanced positive boundary access]\label{thm:unbalanced374}
Below an optional unary trunk let the first branch $u$ have a simple arm of length $a$ and a child of order $k=L+1+b+K$ consisting of $L$ unary vertices followed by $D$. Write $q=P(k+1)$ and $p=P(a)$. A positive boundary order exists except possibly when all of
\[
 a,\ a+1\ \text{are nondyadic},\qquad q\ge a+k,\qquad
 L\le p-a,\qquad p-a-\max(0,L-1)>\max(b,2)
\]
hold. In particular $b\ge a-2$ suffices.
\end{theorem}
\begin{proof}
Restore the optional trunk by prepending consecutive positions. Use the proof of Theorem~\ref{thm:positive-two-branch-port} with its one-branch child replaced by the present child. We give the precise changes. For dyadic $a+1$ use ordinary positive boundary access for the child by that theorem. For $q\le a+k-1$ the reflected construction at $u=q-1$ needs only the same boundary access unless $q-1-k=1$. In that case a nonempty stem gives the reflected boundary endpoint as before. With no stem use reflected position two by Theorem~\ref{thm:positive374}, giving difference four. Its exception would have $k=5$, incompatible with $q=k+2$.

In the remaining range, for dyadic $a$ the construction at $u=a-1$ again needs only position two when $L=0$. For $k=5$ the inequalities force $a=2$. Use $u=3$, simple arm $7,6$, then $v=5$, its terminal four, center one and terminals zero and two.

Otherwise $a\ge5$, $a+2\le p\le2a-2$, $k\ge p$. Use $u=1$ and the folded simple arm of the cited proof. For $L=0$ the position required in $D$ is $p-a$. For $L>p-a$ use the stem starting at $p+1$ on $[a+1,a+L]$, normally ending at its last index, or two before that index if starting there. Position one in $D$ gives a join of two or four. In its exceptional case use position two if starting at the last index, finishing the stem at the penultimate index, and position three otherwise, finishing at the last index. Position three is the reflection of two in order six.

For $1\le L\le p-a$ use the cited proof's arm on $[L+2,L+a]$ followed by zero and its stem on $[2,L+1]$ ending at two. The required relative position is $p-a-L+1$. If this is one and the position-one exception applies, reverse the stem to end at three and use position two instead, possible since $L=p-a\ge2$. In all cases needing position two with $L\le p-a$, the order of $D$ is at least six since $k-L\ge p-L\ge a+1$ when the original required position is two. Thus Theorem~\ref{thm:positive374} applies throughout the asserted range. All replacements keep the child's positive triple of terminal signs alternating with its two negative centers, on the same side of $u$ as in the cited construction.
\end{proof}

\begin{corollary}[Four-branch connector reduction]\label{cor:connector374}
For a full binary tree having four degree-three vertices in its internal core and original root strictly inside a connector, $\tau(T)=2$ unless the four branches form a chain, the root splits them one against three, and the three-branch side satisfies all the exceptional inequalities of Theorem~\ref{thm:unbalanced374}. Even in that range the odd-start template exists.
\end{corollary}
\begin{proof}
The star and the two-against-two split follow from Corollary~\ref{cor:star373}. In the remaining split the three-branch side has negative boundary access by the unbalanced construction in the proof of Theorem~\ref{thm:threecomplete372}. Use the reserved even root as in Corollary~\ref{cor:odd-separated-core}. For even starts join the two positive boundary orders across the negative root as in Theorem~\ref{thm:full-branch-separator}, using Theorem~\ref{thm:unbalanced374} on the larger branch count. The tree is not a path.
\end{proof}

\subsection{Positive positions beyond the simple arm and the three-branch separator theorem}

Retain the notation $D,v,b,S,d,c$ of Theorem~\ref{thm:positive374}, and put $n=2+b+S+d+c$. We first give the path partitions used to reach a prescribed position beyond the simple arm. A dyadic list means a list whose successive absolute differences are powers of two. List sizes count entries.

\begin{lemma}[Three interval partitions]\label{lem:part375}
In each assertion the lists partition $[1,m]$, where $m$ is the sum of their specified sizes.
\begin{enumerate}
\item For sizes $i,j\ge0$, $k\ge1$ and $m\ge10$, there are lists $A,B,U$ of sizes $i,j,k$ such that
\[
 (0,A,-1),\quad (0,B,-2),\quad (-2,U)
\]
are dyadic and the first entry of $U$ is two or six.
\item For $e\ge0$, $d\ge1$, $m=e+d\ge8$ and $h\in\{4,8\}$, there are lists $J,Z$ of sizes $e,d$ with $(0,J,-h)$ and $(0,Z)$ dyadic.
\item For positive sizes $l,b$ other than $(2,1)$ there are lists $B,A$ of sizes $l,b$ with $(0,B)$ and $(0,A)$ dyadic and $B$ ending at one.
\end{enumerate}
\end{lemma}
\begin{proof}
Use the marked edges of Lemma~\ref{lem:threepaths372}. For clarity, at threshold $M$ mark lists of target size at least $M$ as active. When three are active distinguish one of smallest target size. In the finite assertion an inactive list retains its size, an ordinary active list has size $M$ or $M+1$, and the distinguished list has any size from $M$ through $M+3$. The latter contains a consecutive pair $\{m-4,m-5\}$, and ordinary active lists contain pairs $\{m-h',m-h'-1\}$ at distinct offsets $h'\in\{0,2\}$. Use the current maximum for $m$.

The following finite certificates are in \texttt{anc/binary375}. In each case use every initial size tuple satisfying the hypotheses, including all choices of distinction when three are active.
\[
\begin{array}{c|c|c|r}
\text{part}&M&\text{file}&\text{rows}\\\hline
1&10&\texttt{low.txt}&1459\\
2&12&\texttt{high.txt}&308\\
3&10&\texttt{stem.txt}&120
\end{array}
\]
Each row starts with the list sizes in the indicated order, padded to three by a final zero if needed, the activity mask with indices beginning at zero, the distinguished index or $-1$, and respectively the first entry of $U$, the parameter $h$, or one. The lists follow. The verifier \texttt{check375.py} regenerates the keys, checks equality without duplication, and tests the partition, joins, endpoint conditions and marked edges.

For a distinguished target $F$ put $z=\lfloor(F-M)/4\rfloor$ and begin at $F-4z$. Otherwise take $z=0$. Each ordinary active target $T$ starts at $M$ or $M+1$ of the parity of $T-2z$, which is at least $M$. The lower bounds on the sums hold automatically for active tuples. Apply the eight-position insertion of Lemma~\ref{lem:threepaths372} exactly $z$ times, then the four-position insertion while two lists need growth and the single-list insertion for the last even increment. No endpoint changes. This proves all three assertions.
\end{proof}

\begin{theorem}[Prescribed positive positions beyond the simple arm]\label{thm:above375}
Suppose $t>\max(b,2)$ and $n\ge2t+1$. Then $D$ admits a positive order with $v$ at zero-based index $t$ except precisely for the following tuples $(t,b,S,d,c)$:
\[
\begin{gathered}
(3,1,0,2,2),\ (3,1,1,1,2),\ (3,1,1,2,2),\ (3,1,2,1,1),\\
(4,1,1,2,3),\ (4,1,2,2,2),\ (4,2,1,2,2).
\end{gathered}
\]
Reflection gives the corresponding statement at $n-1-t$.
\end{theorem}
\begin{proof}
Write $w$ for the second center. A low coordinate $x$ denotes index $t-x$. The desired sign sequence is $+,-,+,-,+$.

\emph{Stem reaching the low interval.}
Let $l=t-b$ and first suppose $S\ge l$. Use part three of Lemma~\ref{lem:part375} in low coordinates for the initial $l$ stem vertices and the simple arm. The latter has its positive terminal below $t$. The stem ends at $t-1$. If $S>l$ continue at $t+1$ and consecutively through the remaining stem, followed by the positive boundary order of the final two arms. If $S=l$ and $1+d+c\ge4$, use the remaining block starting at $t+1$ with center at $t+3$ by Lemma~\ref{lem:positive-flexible-y}. The join has difference four. If $S=l$ and $1+d+c=3$, then $n=t+4$ forces $t=3$. For $(l,b)=(1,2)$ put the stem at low coordinate two and the arm at low coordinates one and three in that order. The center at $t+2$ joins the stem by difference four and its terminals are $t+1,t+3$.

For $(l,b)=(2,1)$ take low stem coordinates one and three, and simple arm coordinate two. A remaining stem again starts at $t+1$. With no remaining stem and $1+d+c\ge6$ use center $t+5$, joining by difference eight. The four smaller two-arm shapes with $S=l=2$ are included in the finite test below.

\emph{Shorter stem and $t\ge10$.}
Put $g=t-b-S\ge1$ and $e=c-g-1$. Since $d\le c$ and $n\ge2t+1$,
\[
 2c\ge 2g+b+S-1,\qquad d+e=n-t-3\ge t-2.
\]
Suppose $e\ge0$. Apply part one of Lemma~\ref{lem:part375} with sizes $(b-1,S,g+1)$ summing to $t$. Put $w=t+2$. Use $A$ in low coordinates followed by the actual index $t+1$ for the simple arm, and $B$ in low coordinates for the stem. The joins to the simple terminal and to $w$ are exactly the joins to $-1,-2$ of the lemma. If $u$ is the first entry of $U$, take $h=2+u$. Use part two with sizes $e,d$ and this $h$, interpreting high coordinate $y$ as $w+y$. The long arm follows $J$ in high coordinates and then $U$ in low coordinates. Indeed its first low vertex is $w-h$. The short arm follows $Z$ in high coordinates. This exhausts the indices and gives the charged positions in order
\[
 \text{long terminal},\quad t,\quad t+1,\quad w,\quad \text{short terminal}.
\]

If $e<0$, the inequalities force $b=1,S=0,d=c=t-1$. Put the simple terminal at $t-1$ and $w=t-2$. One arm starts at $t+2$, jumps to $t-6$ and exhausts $[0,t-3]$. The other traverses $[t+3,2t-1]$ from $t+6$ to $t+3$, then ends at $t+1$. The interval traversals follow from Lemma~\ref{lem:flexible-endpoint}. The first joins from $w$ have differences four and eight, and the signs occur at the low terminal, $w,t-1,t,t+1$.

\emph{Finite positions and arbitrary final arms.}
For $3\le t\le9$, $1\le b<t$ and $0\le S<t-b$ use threshold sixteen on $d,c$ alone. Check initial sizes from one to seventeen with $n\ge2t+1$, allowing $d>c$ only when both are active. Include also $t=3,b=1,S=2$ with $d+c\le4$, $d\le c$. Apart from the seven displayed exceptions, \texttt{small.txt} supplies $16187$ rows. The fields are $t,b,S,d,c$, the two-bit activity mask in final-arm order, then the simple arm, stem, second center and final arms, all paths listed outwards. The verifier checks the complete key set, permutations, joins, signs and ordinary marks relative to $n-1$. For the seven excluded keys it exhausts every permutation with $v$ fixed and finds none satisfying both conditions.

For an active arm take initial size sixteen or seventeen matching its parity. The initial order is at least twenty when any arm is active, hence at least $2t+1$. Grow the two arms by the ordinary marked insertions of Lemma~\ref{lem:threepaths372}. Their terminal positions and the two centers stay fixed, so no sign changes position. This proves the theorem.
\end{proof}

\begin{theorem}[Both boundary orders through three branches]\label{thm:both375}
Every nonempty rooted tree with at most two children per vertex and at most three vertices having two children admits both a positive boundary order and a negative boundary order.
\end{theorem}
\begin{proof}
For at most two branches use Theorems~\ref{thm:positive-two-branch-port} and~\ref{thm:negative-two-branch}. The balanced case is Theorem~\ref{thm:balanced373}. In the unbalanced case the negative construction is the one used in Theorem~\ref{thm:threecomplete372}, before restoring any trunk. For positive access use the notation and construction of Theorem~\ref{thm:unbalanced374}. Only its simultaneous exceptional inequalities remain. There the required index in $D$ is
\[
 t=p-a-\max(0,L-1)>\max(b,2),\qquad n=k-L .
\]
As $k\ge p$ and $p\le2a-2$, we have $a\ge t+2$ and $n\ge a+t-1\ge2t+1$. Theorem~\ref{thm:above375} therefore supplies exactly the missing order unless one of its seven exceptions occurs.

At $t=4$ all exceptions have $n=9$, but $p-a\ge4$ forces $a\ge9$, impossible. At $t=3$ we have $n\le8$, so $a\le6$ and $p-a\ge3$ forces $a=5,p=8,L\in\{0,1\}$. Retain $n+L\ge8$. This leaves five cases, all with $b=1$. The five rows in \texttt{outer.txt} give $L,S,d,c$ followed by the full order in vertex sequence
\[
 u,\ \text{outer arm},\ \text{outer stem},\ v,\ \text{simple terminal},
 \ \text{inner stem},\ w,\ \text{final arms}.
\]
The verifier checks these five keys, every dyadic difference, the seven alternating signs, the permutation and the power-of-two access at $u$. Thus the local exceptions do not obstruct boundary access. Restore any initial trunk consecutively as before.
\end{proof}

\begin{corollary}[All four-branch connector roots]\label{cor:allconnect375}
If the original root of a full binary tree $T$ has two internal children and each rooted child core has at most three branching vertices, then $\tau(T)=2$. In particular this holds for every internal core with four degree-three vertices and original root strictly inside any connector, with unrestricted chain lengths.
\end{corollary}
\begin{proof}
For even starts concatenate the reflected and ordinary positive boundary orders across the negative root. For odd starts reserve the even root between the negative boundary orders, reflecting the first. Theorem~\ref{thm:both375} gives the four required orders and Theorem~\ref{thm:full-core-reduction} applies exactly as in Theorem~\ref{thm:full-branch-separator}. Two internal children exclude a path. A connector splits four branches either one against three or two against two.
\end{proof}

\begin{corollary}[Even starts on paired exterior arms]\label{cor:paired375}
In a four-branch internal core, let the original root lie on either exterior arm of a branching vertex incident with two exterior arms. Then there is an even-start template with every internal vertex odd.
\end{corollary}
\begin{proof}
Place this branching vertex at zero. The inward component on positive indices has three branches and hence positive boundary access by Theorem~\ref{thm:both375}. On negative indices use the exterior-arm construction of Theorem~\ref{thm:full-double-spider}. Its signs are a single positive for an endpoint root and $+,-,+$ for an interior root. They concatenate across the negative center with the inward positive order. Theorem~\ref{thm:full-core-reduction} gives the template.
\end{proof}

\subsection{Four branches split one against two below the first branch}

We use zero-based positions. In $Y(S,d,c)$ the stem consists of $S$ unary vertices, followed by the center and its arms of lengths $1\le d\le c$. The augmented order includes one special leaf. The following two path partitions will allow a prescribed stem position.

\begin{lemma}[Two partitions for a stem and an extended arm]\label{lem:stem376}
Each pair of lists below partitions $[1,i+j]$ into lists of sizes $i,j$, respectively.
\begin{enumerate}
\item If $i\ge0$, $j\ge1$ and $(i,j)\ne(1,1)$, there are lists $B,U$ for which $(0,B,-1)$ and $(-1,U)$ are dyadic and the last entry of $U$ is at most six.
\item If $i,j\ge1$, $i+j\ge9$ and $2\le h\le7$, there are lists $J,Z$ such that $(-h,J)$ and $(0,Z)$ are dyadic and the last entry of $J$ exceeds that of $Z$.
\end{enumerate}
\end{lemma}
\begin{proof}
Apply the ordinary marked insertions of Lemma~\ref{lem:part375} with threshold twelve. Sizes below twelve remain unchanged, and each larger size begins at twelve or thirteen of the same parity. The finite assertions require each active list to contain a consecutive pair $\{m-r,m-r-1\}$, where $m$ is the initial maximum and active lists receive distinct offsets $r$ from $\{0,2\}$. The initial sizes satisfy the hypotheses. The files \texttt{low.txt} and \texttt{high.txt} in \texttt{anc/binary376} give $181$ and $846$ witnesses respectively. Their fields are $i,j,0$, the activity mask with the first list in bit zero, $-1$, the parameter $h$ (zero in part one), and the lists. The program \texttt{check376.py} checks all keys without duplication, the partitions, path and endpoint conditions, and the marks. Paired four-position insertions followed by a single even insertion preserve all endpoints.
\end{proof}

\begin{theorem}[Negative flexibility with a nonempty stem]\label{thm:stem376}
For $S\ge1$ the augmented one-branch component $Y(S,d,c)$ has a negative order with its root at every prescribed index $t$ in $[0,S+d+c+1]$.
\end{theorem}
\begin{proof}
By reflection assume $2t\le S+d+c+1$. For $t<S$ use the stem interval $[0,S-1]$ from $t$ to its last index, ending instead at the penultimate index if starting at the last and $S\ge2$. Use the singleton for $S=1$. The remaining negative boundary order begins at its center and the join has difference one or two.

Suppose $t\ge S$. Put $g=t-S+1$, $e=c+1-g$, $H=d+e$. Then $2e\ge S-1$ and $H\ge t-1$. For $H\le8$ the exact range is
\[
 1\le S\le t\le9,\qquad 1\le d\le c,\qquad t-1\le S+d+c-t\le8 .
\]
The $620$ orders in \texttt{short.txt} cover it. The key is $(t,S,d,c)$ and the vertices are listed in order of stem, center and arms. In this and the following order files the key is followed by the zero-based vertex number of the terminal receiving the special leaf, or $-1$ for an unaugmented order, then by the assigned positions, with the special leaf last if present. The verifier checks the exact key set, permutation, specified root, terminal choice, edges and alternating signs.

For $H\ge9$ first consider $t=S=2$. Use stem $2,0$ and center one. Relative to the center use $[2,d+1]$ consecutively for the positive arm and $[d+2,d+c+2]$ from $P(d+2)$ for the extended arm. The start belongs to the interval since $P(d+2)\le2d+2$.

In the other cases put the center at $w=t+1$. For $e\ge1$ take $B,U$ from Lemma~\ref{lem:stem376} with sizes $S-1,g$ and interpret low coordinate $x$ as $t-x$. The stem starts at $t$ and continues through $B$ to the center. Write $h=1+U_*$ where $U_*$ is the last low coordinate of $U$. Use the second partition with sizes $e,d$ and parameter $h$, interpreting high coordinate $y$ as $w+y$. The extended arm follows $U$ then $J$, because the last actual position of $U$ is $w-h$. The positive arm follows $Z$. These lists exhaust all positions. The three signs are the negative center, the positive terminal and the special negative leaf, in that order.

Finally $e=0$ forces $S=1,d=c=t-1$ and $t\ge10$. From $w$ the extended arm traverses $[0,t-2]$ from $t-3$ to $t-2$, then jumps to $t+6$. The other arm has the list
\[
 t-1,\ t+3,\ t+5,\quad [t+7,2t]\ \text{from }t+7\text{ to }t+8,\quad t+4,\ t+2.
\]
Both interval paths exist by Lemma~\ref{lem:complete-dyadic-endpoints}. The exterior jumps are dyadic, and $w<t+2<t+6$ gives the signs.
\end{proof}

\begin{theorem}[Negative boundary order for a one-against-two split]\label{thm:split376}
Suppose a rooted component with at most two children per vertex has four branching vertices. If below its first branch the two child components have respectively one and two branching vertices, then it has a negative boundary order.
\end{theorem}
\begin{proof}
Remove the initial unary trunk and put the first branch $u$ at zero. Write $A=Y(a,d,c)$ of order $s$ for the one-branch child. The other child $B$ of order $k$ consists of $L$ unary vertices followed by a two-branch tree $D$ with simple arm $b$ and other child $Y(S,x,y)$, $x\le y$. Thus $k=L+2+b+S+x+y$. We need a positive sequence followed by a negative sequence after $u$, allowing neutral vertices anywhere.

If $s=3$, put $A$ first on $[1,3]$ by positive boundary access and the negative boundary order of $B$ next, beginning at four. Otherwise put $q=P(k+1)$. If $q\le k+s+1$, put $B$ first by positive boundary access and the augmented $A$ on $[k+1,k+s+1]$ with root at $q$. This uses Theorem~\ref{thm:stem376} or Lemma~\ref{lem:negative-flexible-y-complete}, whose stemless exception has $s=3$.

Hence $q>k+s+1$ and $s\ge4$. Since $q\le2k$ we have $s<k$, and $p=P(s+1)\le q/2\le k$ (otherwise $s\ge q/2$). Put $h=p-s-1$. For $L>h$ place $A$ by positive boundary access on $[1,s]$ and the stem of $B$ on $[s+1,s+L]$ from $p$ to the last index, or the penultimate if starting at the last and $L\ge2$. The negative boundary order of $D$ follows with join one or two.

For $L\le h$ the required landing in the augmented $D$ is
\[
 r=h\quad(L=0),\qquad r=h-L+1\quad(L>0).
\]
It belongs to $[0,k-L]$ since $p\le k$. For $L=0$ put $A$ first as above and the root of $D$ at $p$. For $L>0$ place the stem on $[1,L]$ from two to one, using just one if $L=1$. Put $A$ on $[L+1,L+s]$ and the augmented $D$ on the remaining block with root at $1+p$. For $A$ take $G=P(L+1)\le p/2\le s$. The relative index $j=G-L-1$ satisfies $2j\le G-2\le s-2$, so Theorem~\ref{thm:positive-stem-lower-half} gives access at $G$ unless $a=j=0$. Then $L=G-1$. If $G<p/2$ use absolute position $2G$ by Lemma~\ref{lem:positive-flexible-y}, since $s\ge2G$. Otherwise $L\le h$ forces $s=G$. Use the stem $2,3,\ldots,s-1,2s-1$ and put $A$ on $\{1\}\cup[s,2s-2]$ by Lemma~\ref{lem:positive-y-hole}. Now the negative boundary order of $D$ begins at $2s$, adjacent to the stem endpoint.

We justify the prescribed negative landing whenever needed. Reflect to the lower half. Through position fifteen use Theorem~\ref{thm:landing-fifteen}. For larger positions up to $b$ use Theorems~\ref{thm:negative-flexible-two} and~\ref{thm:pure-equality-root}. Beyond $b$ the empty inner stem is covered by Theorem~\ref{thm:zero-stem-all-landings}. For $1\le S\le6$ use Theorems~\ref{thm:one-stem-complete}, \ref{thm:two-stem-complete179}, \ref{thm:three-four-stem180} and~\ref{thm:five-six-stem181}. For $S\ge7$ use Theorems~\ref{thm:short-simple-complete180} and~\ref{thm:three-simple181} if $b\le3$, and otherwise Theorems~\ref{thm:gap-closing-stem} and~\ref{thm:longstem372}.

Consequently the only shapes requiring a separate check have $S=0$ and
\[
 (b,x,y)\in\{(1,1,1),(1,1,2),(1,2,2),(2,1,1)\}.
\]
Here $k-L\le7$ while $k-L\ge p-h=s+1$. Thus $4\le s\le6$, $p=8$, $0\le L\le7-s$. The $38$ rows of \texttt{odd.txt} cover all such shapes with $k\ge8$ and $q>k+s+1$. Their keys are $(a,d,c,L,b,S,x,y)$ and vertex order is $u$, the stem, center and arms of $A$, then the stem of $B$, the root and simple arm of $D$, and the stem, center and arms of its other child. The verifier checks all keys and signed orders directly with $u=0$. Finally prepend any removed trunk consecutively.
\end{proof}

\begin{theorem}[All middle exterior roots of a four-branch chain]\label{thm:middle376}
Suppose the internal core of a full binary tree $T$ has four degree-three vertices arranged along a chain. If the original root lies anywhere on the exterior arm at either of the two middle branching vertices, then $\tau(T)=2$.
\end{theorem}
\begin{proof}
Let $u$ be that middle vertex. For odd starts the inward split is one against two. At an endpoint root use Theorem~\ref{thm:split376} including the unary trunk. At an interior root concatenate the reflected inward negative boundary order and the outward negative path order across the reserved even root, as in Theorem~\ref{thm:full-core-reduction}.

For even starts put $u$ at zero. Denote the exterior length by $m$, and the one- and two-branch connector components by $A,B$ as in Theorem~\ref{thm:split376}. Put $B$ on negative indices by reflected positive boundary access. On positive indices we need the exterior arm together with $A$. The construction in Theorem~\ref{thm:middle-arm-complete} uses only positive boundary access on the negative side, up to its final exceptional choice of side. More explicitly, for $P(s+1)<s+m$ put $A$ first and traverse the exterior block from $P(s+1)$ to its last index. Otherwise $m\le s$, and for $m<s$ the argument there gives $P(m+1)\le s$ using just this one failed buffer. Thus for $m\ge2$ all its positive-side constructions, including Theorem~\ref{thm:middle-two-interior} at $m=2$, apply unchanged to interior roots except when $m=3$, the root has depth one from $u$, and $A=Y(0,2,2)$.

For an endpoint root the exterior arm has only zero charges. When $m=1$ put it at one and $A$ on $[2,s+1]$ with root at two for a nonempty stem, or center four for a stemless component of order at least four. For $s=3$ put the arm at four and $A$ on $[1,3]$ centered at two. For $m\ge2$ the same positive-side constructions work after dropping both exterior signs, since the two-arm component itself has alternating signs. For the small exceptional table at power four use instead \texttt{local.txt}, keyed by $(m,d,c)$ for $(3,1,2),(3,1,3),(3,2,2),(4,1,2)$, listing $u=0$, the neutral exterior arm, center and arms of the stemless $A$. The verifier checks these four positive-side orders independently.

In the remaining interior case reflect $A$ onto the negative side and use exterior indices $2,3,1$. On $[4,k+3]$ put $B$ with root four if $L>0$. If $L=0$ and $k\ge10$, put its root at eight by Theorem~\ref{thm:positive374} or~\ref{thm:above375} at relative index four. The exceptions there at four have order nine. The exterior signs precede the positive order of $B$. For $L=0,k\le9$ the $46$ full positive orders in \texttt{even.txt} have keys $(b,S,x,y)$ and list $u$, the exterior arm, then $A,B$ in the order used for \texttt{odd.txt}. Here $u$ need not be at zero. The verifier checks the entire permutation, edges and signs with the first exterior vertex negative. Theorem~\ref{thm:full-core-reduction} now gives both templates. A single template is impossible since $T$ is not a path.
\end{proof}

\begin{corollary}[Even starts throughout the four-branch class]\label{cor:even376}
Every full binary tree with four degree-three vertices in its internal core admits an even-start template with every internal vertex odd. For the two-template question only roots on paired exterior arms remain to be considered.
\end{corollary}
\begin{proof}
The tree of branching vertices is a path or a star. Connector roots are covered by Corollary~\ref{cor:allconnect375} and its proof, and paired exterior arms by Corollary~\ref{cor:paired375}. The only other positions are those of Theorem~\ref{thm:middle376}.
\end{proof}

\subsection{The four-branch chain with an end exterior root}

We treat a rooted four-branch component whose branching vertices occur successively along one descending path. Delete any unary trunk. Denote the first branch by $u$, its simple arm length by $a$, and the number of unary vertices before the next branch $v$ by $L$. At $v$ the simple arm length is $b$, followed on the other side by $M$ unary vertices and a two-branch component $D$ rooted at its first branch. In $D$ the simple arm length is $c$ and the other child is $Y(S,x,y)$ with $x\le y$. Write
\[
 N=2+c+S+x+y,\qquad K=M+N,\qquad k=L+1+b+K .
\]
All orders in this subsection use zero-based positions. The order of $D$ before augmentation is $N$.

We use the negative position classification collected in the proof of Theorem~\ref{thm:split376}. On $[0,N]$ every position for the root of the augmented $D$ is available unless
\[
 (c,S,x,y)\in\mathcal E=\{(1,0,1,1),(1,0,1,2),(1,0,2,2),(2,0,1,1)\}.
\]
In particular this possible exception has $N\le7$. Position zero is always available by Theorem~\ref{thm:negative-two-branch}.

\begin{lemma}[Positions within the two initial paths]\label{lem:within377}
Consider the rooted component starting at $v$, with its simple arm and its $M$-vertex stem leading to $D$. If $1\le t<b+M$, it admits an augmented negative order with $v$ at $t$.
\end{lemma}
\begin{proof}
First let $t<b$. When $P(K+2)\le b+K+1$, use Lemma~\ref{lem:negative-component-detour} with positive boundary access for the child of order $K$. Otherwise put $\beta=b-t$, $G=P(\beta+1)$. Then $b\le K$ and $G\le K+1$: indeed $b\le P(K+2)/2-1$ since $K\ge P(K+2)/2-1$ and $b+K+1<P(K+2)$.

Use the strict-range construction of Theorem~\ref{thm:negative-flexible-two}. Explicitly, traverse $[0,t-1]$ from $t-2$ to $t-1$ (or the singleton), then $t+1,\ldots,b$. For $M=0$ put the root of $D$ at $t+G$ on the remaining augmented block, of relative index $G-\beta-1$. For $M>G-\beta-1$ the stem on $[b+1,b+M]$ starts at $t+G$ and ends at its last index, or the penultimate if necessary, followed by the negative boundary order of $D$.

For $1\le M\le G-\beta-1$ put the stem on $[t+1,t+M]$ ending at $t+1$, starting at $t+2$ unless it is a singleton. The simple arm uses $[0,t-1]$ then $[t+M+1,b+M]$, with crossing difference $P(M+2)\le2(M+1)\le b+M$ as in the cited proof. Place the root of $D$ at $t+1+G$ in the final augmented block, of relative index $G-\beta-M\le N$. In all three cases the negative sign at $v$ precedes the positive simple terminal and the negative order of $D$. For the two prescribed landings with shape in $\mathcal E$, we have $\beta\le K-M=N$ and $M\le\beta-1\le6$. The finite check below supplies these cases.

Now suppose $b\le t<b+M$. We put the simple terminal above $t$ and normally start the negative boundary order of $D$ at $n_0=1+b+M$. For $t>b$, use Lemma~\ref{lem:two-low-paths} with $r=t$ to place the simple arm before its last vertex and the first $t-b+1$ stem vertices below $t$. The simple terminal is $t+1$ and the stem continues consecutively from $t+2$ into the boundary order. For $t=b\ge2$, use the equality construction of Theorem~\ref{thm:negative-flexible-two}: the first stem vertex is $b-2$ and the simple arm uses the other low positions followed by $b+1$. The jump from $b-2$ to $b+2$ is four.

For $t=b=1$ and the two exceptional low-path pairs, the following table gives the simple arm and an initial stem of length $m$. When $M\ge m$, continue consecutively from $1+b+m$, starting $D$ there if $M=m$.
\[
\begin{array}{cc|c|l|l}
 t&b&m&\text{arm}&\text{stem}\\\hline
 1&1&2&3&0,2\\
 3&2&3&1,5&2,0,4\\
 5&3&4&1,2,6&7,3,4,0
\end{array}
\]
Only $M=m-1$ remains. For these three rows respectively use
\[
\begin{array}{cc|l|l|c}
 t&b&\text{arm}&\text{stem}&\text{relative root of }D\\\hline
 1&1&2&0&1\\
 3&2&2,4&1,0&3\\
 5&3&1,2,6&3,4,0&1
\end{array}
\]
The last joins to the block beginning at $n_0$ have differences four, eight and eight.

The file \texttt{local.txt} in \texttt{anc/binary377} gives $78$ complete orders. For each shape in $\mathcal E$ take the three last triples $(t,b,M)$ and all $0\le M\le6$, $1\le t<b\le K$ with $P(K+2)>b+K+1$ and $M\le P(b-t+1)-(b-t)-1$. The key is $(t,b,M,c,S,x,y)$. Next comes the zero-based vertex number receiving the special leaf, then positions in vertex order $v$, its arm, the stem to $D$, the root of $D$, its arm, the stem and center of the final fork, its two arms and the special leaf. The verifier \texttt{check377.py} regenerates this domain, tests exact coverage without duplication and checks the root, terminal choice, permutation, edges and alternating signs.
\end{proof}

\begin{theorem}[Negative boundary order along four successive branches]\label{thm:end377}
Every rooted component described above has a negative boundary order, without restrictions on its chain lengths.
\end{theorem}
\begin{proof}
Put $u$ at zero. If $P(k+1)\le k+a+1$, place the child of order $k$ first by Theorem~\ref{thm:both375} using positive boundary access, then the simple arm extended by the special leaf starting at $P(k+1)$. If $p=P(a+1)\le a+L$, place the simple arm first, then the stem starting at $p$ and ending next to the negative boundary block rooted at $v$, or two positions from it, as in Corollary~\ref{cor:full-three-outer-buffer}.

Suppose both tests fail. Put
\[
 H=p/2,\quad \delta=\mathbf1_{\{L>0\}},\quad
 t=p-a-1-L+\delta,\qquad F=b+M .
\]
Then $H\le a$, $p\le k$ and $0\le L\le p-a-1$. Indeed $P(k+1)>k+a+1$ gives $a<k$ and $p\le P(k+1)/2\le k$. For $t<F$ use the assembly of Theorem~\ref{thm:negative-unbalanced-flex} with Lemma~\ref{lem:within377}, using Theorem~\ref{thm:both375} when $t=0$. For $L=0$ the simple arm comes first and $v=p$. Otherwise the stem on $[1,L]$ ends at one, the simple arm occupies $[L+1,L+a]$ from $P(L+1)$, and $v=p+1$. In both cases the required relative position is $t$.

Assume henceforth $1\le F\le t$. We shall generally place the positive terminal of the outer arm before $v$, the positive terminal of the next arm after $v$, and then all signs of the negative order of $D$. Write
\[
 e=H-t=a+L+1-\delta-H,\qquad 1\le e\le H-1.
\]
In particular $L\le e$. We have
\[
 N=k-L-1-F\ge2H-L-1-t=H+e-L-1\ge H-1 .
\]
If the shape belongs to $\mathcal E$, then $H\le8$. In this case \texttt{outer.txt} covers all $92$ keys $(a,L,t,b,M,c,S,x,y)$ with $1\le a<16$, $0\le L\le p-a-1$, $1\le b$, $0\le M$, $b+M\le t$, and $P(k+1)>k+a+1$. The row convention is that of \texttt{local.txt} with $u$, its arm and the $L$ stem vertices prepended to the vertex list. The verifier checks these complete orders with $u=0$. We may thus assume unrestricted negative root positions in $D$.

For $H<8$ use the $26$ rows of \texttt{prefix.txt}. The keys $(a,L,b,M)$ satisfy $1\le a<8$, $0\le L\le p-a-1$ and $1\le b\le F\le t$, apart from $(2,0,1,0)$. Each key is followed by a relative position $j$ and the positions of $u$, its arm, the stem to $v$, $v$, its arm and the stem to $D$. The verifier checks this permutation of $[0,m-1]$, $m=2+a+L+F$, its edges and sign order, and the join to $m+j$ with $0\le j\le4\le N$. For the omitted key take $u=0$, arm $4,3$, $v=2$ and its terminal one. The signs still alternate and $D$ starts on the block beginning at five with root at six.

\emph{Moving to the smaller power.}
Let $H\ge8$. Put the initial stem on $[1,L]$ from two to one when $L\ge2$, using the singleton one when $L=1$. Set $v=H+\delta$, so the incoming difference is $H$. The outer arm must use the low interval $I=[L+1,v-1]$ and $e$ further positions above $v$. The next arm and the stem to $D$ use $F$ positions above $v$. Describe all these high positions by offsets from $v$. The augmented block for $D$ begins at offset $F+e+1$.

Normally assign offsets $[1,F]$ to the next arm and stem. If both are present, put the shorter path first and start the other at the least power exceeding the shorter length, as in Theorem~\ref{thm:full-spider-core}. If only one is present it starts at one. The outer arm uses offsets $[F+1,F+e]$. We give the detours explicitly. Each ends in $I$.

For $L=0$ and $F+e=H$ start the outer arm at $2H$, descend through its high block, jump by $H$ to $F+1$ and exhaust $I$ from there. This applies for $e\ge2$. For $L>0$, $L=H-1$ we have $e=H-1,F=1$. Start at $2H$ and traverse the high block $[H+3,2H+1]$ to $H+4$, then jump to the singleton $I=\{H\}$.

In the other cases with $e\ge2$, except $L>0,e=2,F=H-2$, traverse $I$ consecutively, ascending from one for $L=0$ and descending from $H$ otherwise. Insert the entire high block at an adjacent pair in
\[
 I\cap[\delta+F+1,\delta+F+e],
\]
using its translates by $H$ as the endpoints of the inserted path. For $L=0$ the translated-back interval is contained in $I$. For $L>0$ the intersection has endpoints $\max(L+1,F+2)$ and $\min(H,F+e+1)$. It has at least two positions since $L\le\min(e,H-2)$, $F\ge1$ and $F\le H-3$ in this case. For $e=4$ a pair containing a boundary of the translated-back interval is available: at most the upper endpoint is lost on the right, and if it is lost then $F=H-4$ and $L\le4$, so the lower endpoint is retained. Lemma~\ref{lem:complete-dyadic-endpoints} gives the path.

For $L>0,e=2,F=H-2$ instead give offsets one and two to the outer arm. Insert them on the descending low edge with endpoints $H/2+3,H/2+2$ using jumps $H/2$. The other paths use offsets $[3,H]$. If both are present, split a traversal from four to eight into their two sizes, reversing the second piece to start at eight. A single path starts at four.

Finally for $e=1$ we have $L=\delta$. Normally let the outer arm start at $\delta+1$, jump to $v+1$, return to $\delta+1+H/2$ and exhaust the rest of $I$. The two other paths use offsets $[2,F+1]$, splitting a traversal from two to four as above if both occur, or starting at two for one path. If $F=2$ and both occur, use instead offsets one and two for those paths. Start the outer arm at $\delta+1$, ascend to $\delta+3$, jump to $v+3$, then to $\delta+3+H/2$ and exhaust the remaining low interval. All stated return positions lie in the unused low interval since $H\ge8$.

It remains to join the final block. Let $z$ be the offset of the stem endpoint, or zero for no stem. Set $g=F+e+1-z$. The required relative position is $P(g)-g$. Since $1\le g\le H+1$, this is at most $H-1\le N$. The signs now alternate from $u$ through the two terminals and $v$ to the negative order of $D$. Restore the initial unary trunk consecutively.
\end{proof}

\begin{corollary}[Four branching vertices in a chain]\label{cor:chain377}
If the internal core of a full binary tree has four degree-three vertices arranged along a chain, then $\tau(T)=2$ for every possible original root position.
\end{corollary}
\begin{proof}
Connector roots and middle exterior roots are covered by Corollary~\ref{cor:allconnect375} and Theorem~\ref{thm:middle376}. For a paired exterior root use Corollary~\ref{cor:even376} for the even start. At an endpoint root apply Theorem~\ref{thm:end377} to the entire internal core including its trunk. For an interior root use that theorem on the inward component and a negative path order on the outward component, reserving the even root between them as in Corollary~\ref{cor:odd-separated-core}. Theorem~\ref{thm:full-core-reduction} gives the odd-start template. The tree is not a path.
\end{proof}

\subsection{The four-branch star and the complete four-branch theorem}

All positions are zero-based. We first record the middle position omitted by the lower-half positive access theorem.

\begin{lemma}[Middle position of a stemmed fork]\label{lem:middle378}
If $S\ge1$ and $Y(S,d,c)$ has odd order $2r+1$, its root can occupy position $r$ in a positive order except for $(S,d,c)=(2,1,1)$.
\end{lemma}
\begin{proof}
For $S>r$ the first construction of Theorem~\ref{thm:positive-stem-lower-half} applies unchanged. For $S\le r$ and $c\ge r-S+2$ the low partition and the two insertions in that proof use only this latter inequality, with high interval length $d+c-(r-S+2)=r-2$. Otherwise $2c\ge2r-S$ forces $S=1$ or two. For $S=1$ we have $d=r-1,c=r$. Put the center at $r+1$, the longer arm decreasingly from $r-1$ to zero and the shorter arm consecutively above the center. For $S=2$ we have $d=c=r-1$. Put the stem at $r,r-1$ and the center at $r+1$. For $r\ge3$ exhaust $[0,r-2]$ from $r-3$ for one arm, placing the other consecutively above the center. For $r=2$ the center would have to be one or three. By reflection take one. Its terminals must include zero and one of three and four, hence zero and three. The remaining stem position four does not join one.
\end{proof}

Consider a component with first branch $u$, a simple arm of length $a$ and a second child consisting of $L$ unary vertices leading to the central branch $v$ of the star. Its two children are
\[
 A=Y(S,d,c),\quad B=Y(R,x,y),\qquad
 s=1+S+d+c\le k=1+R+x+y,\quad K=L+1+s+k ,
\]
where $d\le c$ and $x\le y$. We seek a negative order with $u$ at zero. Whenever $k\ge4$, the augmented $B$ admits every root position by Theorem~\ref{thm:stem376} and Lemma~\ref{lem:negative-flexible-y-complete}. Thus if an initial block $[0,m-1]$ containing everything except $B$ has alternating signs from negative to positive, it suffices that
\[
                 P(m-v)-(m-v)\le k,                         \tag{*}
\]
where $v$ also denotes its position. Indeed this is the relative position to use in the final block.

\begin{lemma}[Small initial blocks]\label{lem:small378}
For $k\ge4$ a negative boundary order exists when $(a,L)=(2,0)$, and also when $s=3$, $a\in\{2,4,8\}$ and $L\in\{0,1\}$.
\end{lemma}
\begin{proof}
The certificates here and below are in \texttt{anc/binary378}. Vertex order is $u$, its simple arm, the initial stem of length $L$, $v$, then $A$ and $B$, listing within each fork its stem, center and arms. Paths are listed outwards. The file \texttt{prefix.txt} gives $54$ rows with key $(a,L,S,d,c)$ followed by positions through $A$. These cover $(a,L)=(2,0)$ with $4\le s\le9$, and $s=3$ with the five other pairs in the statement. The verifier \texttt{check378.py} regenerates the keys, checks the permutation, every edge, $u=0$, and the alternating signs. It tests the stronger bound in $(*)$ with $s$ in place of $k$.

For $a=2,L=0,s\ge10$ put the simple arm at $2,1$ and $v=4$. The fork $A$ uses $\{3\}\cup[5,s+3]$. Its three signs must lie above four. For $S\ge2$ use stem three followed by $5,\ldots,S+3$, and then the ordinary positive boundary order. For $S=1$ use stem three and center seven, by positive flexibility in $[5,s+3]$.

For $S=0$ put the center at six. If $d\ge3$, traverse $[7,d+4]$ from eight to seven (singleton seven for $d=3$), then three and five. The other arm exhausts $[d+5,s+3]$ from $6+P(d-1)$, possible since $c\ge d$. For $d\le2$ place the shorter arm consecutively from eight and traverse $[8+d,s+3]$ from ten to eleven followed by seven, three and five. Here $d+c\ge9$ ensures the prescribed traversal by Lemma~\ref{lem:complete-dyadic-endpoints}. In all cases $m-v=s$, so $(*)$ holds.

It remains to treat $a=2,L=0,s=3$. For $R>0$ put the simple arm at $1,3$, $v=4$, the center of $A$ at six with terminals five and seven, and the first stem vertex of $B$ at two. Place the remaining augmented fork on the block beginning at eight with its root at ten, joined to two by difference eight. The only exception to negative flexibility is $R=x=y=1$, covered by \texttt{direct.txt} below.

For $R=0$ extend the longer arm of $B$ by the special leaf. Use the two ordinary marked insertions of Lemma~\ref{lem:part375} with threshold twelve on $x,y$ before augmentation. The file \texttt{arms.txt} contains all $92$ initial pairs $1\le x,y\le13$, $x\le y$ unless both are active. Each row gives $x,y$, the activity mask in arm order starting with bit zero, and the full positions with the special leaf last. The verifier checks exact coverage, the negative order, and consecutive pairs at distinct offsets chosen from zero and two below the maximum on the active paths, including the leaf in the extended path. For each target size at least twelve start at twelve or thirteen of matching parity. Paired four-position insertions and the final even insertion preserve both endpoints. Inserting before the special leaf simply moves its parent to the last new internal vertex, leaving all charged positions unchanged.
\end{proof}

\begin{theorem}[Negative boundary order for the four-branch star]\label{thm:star378}
The component described above has a negative boundary order for all choices of lengths. An arbitrary unary trunk may precede $u$.
\end{theorem}
\begin{proof}
As in Theorem~\ref{thm:end377}, the two buffer cases
\[
 q=P(K+1)\le K+a+1 \qquad\text{or}\qquad p=P(a+1)\le a+L
\]
follow by positive or negative boundary access for the three-branch child from Theorem~\ref{thm:both375}. Assume neither. Then $p\le K$ as in that proof. Put
\[
 H=p/2,\quad Q=q/2,\quad \delta=\mathbf1_{\{L>0\}},\quad
 t=p-a-1-L+\delta,\quad e=H-t .
\]
If $t=0$, then $L=0$ and $p=a+1$, so use the simple arm first and negative boundary access at $p$. Hence $1\le t\le H-1$, $H\le a$, and $L\le e\le H-1$.

For $k=3$ both forks are stemless with unit arms. Since $2H\le K=L+7\le H+6$, we have $H\le4$. The file \texttt{direct.txt} covers the seven pairs with $1\le a<8$, $0\le L\le p-a-1$, $q>K+a+1$ and $t>0$, and also the remaining exceptional case of Lemma~\ref{lem:small378}. Its keys are $(a,L,R)$ with $S=0,d=c=x=y=1$. Each key is followed by the zero-based vertex number receiving the special leaf and the full positions with the leaf last. The verifier checks the precise domain and complete signed orders.

Take $k\ge4$. We place the initial stem on $[1,L]$ from two to one (singleton one when $L=1$), put $v=H+\delta$, and use
\[
 I=[L+1,v-1]
\]
for the low part of the simple arm. It also uses $e$ positions above $v$ and ends in $I$. Describe positions above $v$ by their offsets. Use offsets $[1,s+e]$ for the high part of the arm and the positive order of $A$. The key inequality is
\[
                  s+e+1\le Q\le s+e+1+k .
\]
Indeed $Q\le K$ and $L\le e$, whereas $2Q>K+a+1=s+k+H+e+1+\delta$ and $k\ge s$. Thus $B$ can always start its negative order with root at $v+Q$. The resulting signs are the negative $u$, positive simple terminal, negative $v$, positive triple of $A$ and negative triple of $B$.

We may assume $H\ge4$. For $H=2$ only $a=2$, $L=0,1$ arise. Lemma~\ref{lem:small378} leaves $L=1,s\ge4$. Use arm $4,2$, $v=3$, and $A$ on offsets $[2,s+1]$ with root at offset two for a stem or center at offset four otherwise.

\emph{Placing the arm before the fork.}
We first describe a placement of the simple arm using offsets $[1,e]$, independent of $A$. For $e=1$ we have $L=\delta$. Start at $\delta+1$, jump to $v+1$, return to $\delta+1+H/2$ and exhaust the unused part of $I$. For $e\ge2,L=0$ ascend through $I$ from one, inserting the high interval between one and two by jumps $H$. For $e\ge2,0<L<e$ descend through $I$ from $H$ and insert the high interval between $e+1$ and $e$ by jumps $H$. These insertions traverse the high interval between the translates of the specified endpoints.

For $L=e=H-1$ traverse the high interval $[H+2,2H]$ from $2H$ to $H+2$, then end at $H$. For $2\le L=e\le H-2$ and $H\ge8$ descend through $I$ and insert the high interval by jumps $H/2$ at a consecutive pair in
\[
             [e+1,H]\cap[H/2+2,H/2+1+e].
\]
This intersection contains at least two positions, and for $e=4$ it contains the left endpoint of the second interval and its successor. Thus Lemma~\ref{lem:complete-dyadic-endpoints} applies. For $H=4,L=e=2$ take the arm $4,6,7,3$.

On offsets $[e+1,e+s]$ the desired relative root of $A$ is $j=P(e+1)-e-1$. Whenever $s>t$ we have $0\le j\le t-1\le s-2$. A stemmed fork admits that position by Theorem~\ref{thm:positive-stem-lower-half}, reflection and Lemma~\ref{lem:middle378}, except possibly $s=5,j=2$. A stemless fork admits every interior position. For $j=0$ one may instead use position $e+1$ if $s\ge e+3$. If $e+1$ is dyadic and less than $H$, then $t\ge e+2$ so this last condition holds for $s>t$. We handle the exceptions below.

\emph{Placing the fork first.}
For $s\le t$ put $A$ first on offsets $[1,s]$ by positive boundary access and give the arm offsets $[s+1,s+e]$. For $H\ge8,e\ge2$ use the ordinary detour of Theorem~\ref{thm:end377} with $F=s$. Its only relevant exception is $L>0,e=2,s=H-2$. There use the arm first instead, since $j=1$ is available for $s\ge3$. For $H=4$ the inequality $s\le t$ requires $e=1$. At $e=1$ and any $H$, the arm-first placement works for $s\ge4$ using relative position zero with a stem and two without a stem. For $s=3,H\le8$ use Lemma~\ref{lem:small378}. For $s=3,H\ge16$ put the fork first, ascend from $\delta+1$ to $\delta+4$, jump to $v+4$, return to $\delta+4+H/2$ and exhaust the remaining low positions.

If $s>t,s=5,j=2$, then $P(e+1)=e+3$, $3\le t<5$, so $H=e+3\ge8$ and $e=H-3$. Put the fork first. Insert its following high interval by jumps $H$ on a consecutive pair in $I\cap[\delta+6,\delta+5+e]$. This intersection contains the last two positions of $I$, and $e\ge5$. Traverse $I$ from one upwards if $L=0$, or from $H$ downwards otherwise.

\emph{The last stemless case.}
It remains that $e=H-1$, $t=1$, $s\le H+1$. For $L\le1$ put $A$ first. Traverse $I$ consecutively as above and insert the high interval by jumps $2H$ on a consecutive pair in
\[
 I\cap[\delta+s+1-H,\delta+s-1].
\]
Translating by $-\delta$ gives $[1,H-1]\cap[s+1-H,s-1]$, with at least two positions since $3\le s\le H+1$. The high interval has length $H-1\ne4$.

For $L\ge2$ normally reverse the initial stem placement to start at one and end at two. Move $v$ to $H+2$, so the arm now uses $[L+1,H+1]$ and the high interval $[H+3,2H]$. Start at $2H$, traverse the latter interval to $H+4$ and jump to $H$ to exhaust the low interval. For $H=4$ instead start $8,7$ and jump to five to exhaust the low interval. The fork $A$ now starts at offset $H-1$ with center at offset $H$. The gap for $B$ is $s+H-1$. The previous power $Q$ works unless $Q=K$ and $L=H-1$, since $Q\le K=s+k+L+1$. In this exceptional equality, if $s\ge H-1$ then $Q=s+k+H\ge3H-2$, hence $Q\ge4H$. Now $Q/2$ lies between $s+H-1$ and $Q-1$.

Finally if $L=H-1$ and $s\le H-2$, one may keep $v=H+1$. Put the stem at $H,H-1,\ldots,3,1$ and $A$ first. Traverse $[H+s+2,2H+s]$ from $2H$ to $2H+2$ and jump to two, the remaining low index. Here $H\ge8$ and the original power $Q$ applies. All cases give the required alternating order. Prepending an initial unary trunk consecutively completes the proof.
\end{proof}

\begin{theorem}[Full binary trees with at most four branching vertices in the internal core]\label{thm:fourcomplete378}
Let $T$ be a nonsingleton full binary tree whose internal core has at most four vertices of degree three. Then $T$ admits both parity templates. In particular
\[
                    \boxed{\tau(T)=2\quad\text{unless }T\text{ is a path}.}
\]
There are no restrictions on the chain lengths or on the original root position.
\end{theorem}
\begin{proof}
The case of at most three branches follows from the classification through Theorem~\ref{thm:threecomplete372}. For four branches the suppressed branching structure is either a path or a star. Corollary~\ref{cor:chain377} handles the path. For the star, connector roots are covered by Corollary~\ref{cor:allconnect375} and every even start by Corollary~\ref{cor:even376}.

For an exterior endpoint root the inward core, including its unary trunk, has the negative boundary order of Theorem~\ref{thm:star378}. For an interior exterior-arm root, take the same inward order and the negative order of the outward path. Reflect the first and reserve the even root at their junction as in Corollary~\ref{cor:odd-separated-core}. Theorem~\ref{thm:full-core-reduction} gives the odd-start template in either case. Proposition~\ref{uni:prop:template-one} excludes a single template for a nonpath.
\end{proof}

\subsection{Induction beyond a fixed number of branches}

The next two constructions apply to arbitrarily many branches. The first keeps the prescribed path lengths and propagates intervals of available root positions. The second combines two arbitrary components when one connector has enough unary vertices. We continue to use zero-based positions. For a rooted tree $C$ with at most two children per vertex, write $\mathcal R_w(C)$ if each position $1,\ldots,w$ is available for a positive order and each position $0,\ldots,w-1$ for a negative order. These orders may be chosen separately. In particular $\mathcal R_1$ gives both boundary orders.

\begin{theorem}[Propagation of signed root positions]\label{thm:propagate379}
Suppose $\mathcal R_w(C)$ with $w\ge4$. At a new root $v$ place a simple arm of length $b\ge1$ and, as the other child component, $L\ge0$ unary vertices followed by $C$. Call the result $D$. Let $D_b$ be the greatest power of two at most $b$. If
\[
               D_b\le w\qquad\text{or}\qquad L\ge D_b-w+1,
\]
then $\mathcal R_{b+L}(D)$ holds.
\end{theorem}
\begin{proof}
Put $v$ at the prescribed position $t$. We keep the special leaf, when required, in $C$. For a positive order we want the simple terminal below $t$, with all nonzero signs of $C$ above $t$. For a negative order the simple terminal must be above $t$ but before the nonzero signs of $C$. The root sign is negative and the stem is neutral.

\emph{The arm reaches across the root.}
Consider $1\le t\le b$ for a positive order or $0\le t<b$ for a negative order. Put
\[
 g=b+1-t,\qquad p=P(g),\qquad h=p-g .
\]
Here $h\le D_b-1$, since $g\le b+1\le2D_b$. Initially assign the arm $[0,b]\setminus\{t\}$. In the positive case traverse the upper part from $t+2$ to $t+1$ when it has at least two vertices, using a singleton or omitting it when appropriate. Continue downwards from $t-1$ to zero. In the negative case traverse the lower part from $t-2$ to $t-1$ when possible, with the same short-interval conventions, then ascend from $t+1$ to $b$. Thus the arm starts at dyadic distance and any crossing has difference two.

When $L=0$ the hypothesis forces $D_b\le w$. Use relative position $h$ on the block starting at $b+1$ for $C$, except that a positive order with $h=0$ uses relative position $g$ instead. In this exception $g$ is dyadic and $g\le b$, hence $g\le w$. The two possible joins have differences $p$ and $2g$.

When $L>h$ traverse $[b+1,b+L]$ from $t+p$ to its last index, followed on the remaining block by relative position one for a positive order or zero for a negative order. If the stem starts at its last index and $L\ge2$, finish instead at the penultimate index and use relative position two for a positive order or zero for a negative order. These joins have differences four and two. A singleton needs no change.

Now let $1\le L\le h$. In particular $g$ is not dyadic, $g\ge3$ and $L\le g-2$. Put the stem on $[t+1,t+L]$ from $t+2$ to $t+1$, or at the singleton $t+1$. The new upper part of the arm is $[t+L+1,b+L]$. In coordinates relative to $t$ its endpoints for traversal are
\[
                 X=P(L+1),\qquad Y=P(L+2)-1.
\]
Both belong to $[L+1,L+g-1]$ since $P(L+2)\le2(L+1)\le L+g$. They are distinct since two powers at least two cannot differ by one. If this interval has four positions then $g=5$ and the possible pairs for $L=1,2,3$ are $(2,3),(4,3),(4,7)$, none the forbidden middle pair. Use Lemma~\ref{lem:complete-dyadic-endpoints}. For positive signs go from $t+X$ to $t+Y$ and descend from $t-1$ to zero. For negative signs with $t>0$ use the earlier lower traversal ending at $t-1$, then go from $t+Y$ to $t+X$. For $t=0$ simply go from $X$ to $Y$. All these joins are dyadic.

On the block beginning at $b+L+1$ use relative position $h-L+1$ for $C$. The join from $t+1$ has difference $p$. This index is at least one and at most $w-1$, since $h-L+1\le D_b-L$ and either $D_b\le w$ or $L\ge D_b-w+1$.

\emph{The stem supplies low positions.}
For positive signs with $b<t\le b+L$, put $l=t-b$. In low coordinates $x$ representing $t-x$, use part three of Lemma~\ref{lem:part375} for the first $l$ stem vertices and the simple arm. The stem ends at $t-1$. If $L>l$, continue at $t+1$ and consecutively thereafter, then use relative position one in $C$. If $L=l$, use relative position two in the block starting at $t+1$, with join four. For $(l,b)=(2,1)$ use low stem coordinates one and three and arm coordinate two. Now the stem ends at $t-3$ and joins $t+1$ by difference four if it continues. Otherwise use relative position four in $C$, with join eight.

For negative signs with $b\le t<b+L$, use the second part of Lemma~\ref{lem:within377}, replacing its final two-branch component by $C$ and its stem length $M$ by $L$. More explicitly, for $t>b$ the low paths of Lemma~\ref{lem:two-low-paths} place the simple terminal at $t+1$ and give a stem join to $t+2$. For $t=b\ge2$ use the low stem vertex $b-2$ and the equality construction there. The two short tables of Lemma~\ref{lem:within377} handle $t=b=1$ and the exceptional pairs $(t,b)=(3,2),(5,3)$. Their only required negative positions in the final block are zero, one and three, all available. None of these placements uses any other feature of the final component. This proves both assertions.
\end{proof}

\begin{corollary}[Chains of unbounded length]\label{cor:chains379}
Start with a component satisfying $\mathcal R_w$ for some $w\ge4$. Successively add a branch with parameters $(b_i,L_i)$ as in Theorem~\ref{thm:propagate379}, in order from the initial component outwards. At step $i$ it suffices to check the displayed condition of that theorem with the current $w$, then replace $w$ by $b_i+L_i$, requiring $w\ge4$ before each further step. The final component has both boundary orders, also after prepending any unary trunk.

In particular fix any power $m\ge4$ of two. Begin with a two-arm fork of order at least $m+2$. At every subsequent branch one may independently choose
\[
             1\le b_i\le2m-1,\qquad L_i\ge\max(0,m-b_i).
\]
There is no restriction on the number of steps. All full binary trees with these internal cores have $\tau=2$.
\end{corollary}
\begin{proof}
The starting fork satisfies $\mathcal R_m$ by Lemmas~\ref{lem:positive-flexible-y} and~\ref{lem:negative-flexible-y-complete}. The displayed conditions give $D_{b_i}\le m$ and $b_i+L_i\ge m$. Induction gives the assertion. Prepending unary vertices consecutively preserves both boundary orders. Theorem~\ref{thm:full-core-reduction} gives the templates, and the presence of a fork excludes a path.
\end{proof}

\begin{theorem}[Joining two components across a unary path]\label{thm:join379}
Let $A,B$ be nonempty rooted components, each admitting both boundary orders. At a new root attach $A$ and a path of $L$ unary vertices followed by $B$. Write $s=|A|$. If a power $p\ge s+1$ satisfies
\[
            g=p-s-1=0\qquad\text{or}\qquad 2\le g\le L-2 ,
\]
then the new component has both boundary orders. Moreover, if the special leaf of the negative boundary order of $B$ is last, the same is true of the new negative order.
\end{theorem}
\begin{proof}
For the positive order put the new root at $p-1$ and the reflected positive boundary order of $A$ on $[g,p-2]$. For $g=0$ simply use the $L$ stem positions consecutively from $p$, followed by the positive boundary order of $B$. For $g\ge2$ the stem starts at $p$, traverses $[0,g-1]$ from zero to one, returns to $p+1$, then continues consecutively for its remaining $L-g-2$ vertices. Both detour jumps have difference $p$. The order of $B$ begins at $p+L-g$, so its first exterior position is precisely the last stem vertex. All charged positions of $A$ precede the negative root, and those of $B$ follow it.

For the negative order put the root at zero and put $A$ on $[1,s]$ by positive boundary access. If $L>0$, traverse $[s+1,s+L]$ from $p$ to the last index, which is possible since either $g=0$ or $L\ge g+2$, using the singleton when necessary. The negative boundary order of $B$ follows. For $L=0$ it starts at $p$ directly. The signs alternate and the final block retains its special leaf.
\end{proof}

For a rooted tree $C$ with at most two children at each vertex let $\widehat C$ denote its full binary completion, obtained by attaching enough new leaves at every vertex of $C$ to give it two children. Its internal core is $C$. A positive boundary order together with a negative boundary order having the special leaf last gives a strict boundary pair for $\widehat C$. Indeed the even-start root offset is $2r+1$ if its compressed index is $r$, and the odd-start root and special leaf occupy the first and last positions. The remaining leaves are matched by Theorem~\ref{thm:full-core-reduction}.

\begin{theorem}[Subdivisions avoiding dyadic child orders at every split]\label{thm:subdivision379}
Let $C$ be a rooted tree of order $n\ge2$ with at most two children per vertex. There is a subdivision $C'$ of $C$, with root unchanged, such that
\[
 |C'|=O\!\left(n^{\log_\varphi 2}\right),\qquad \varphi=(1+\sqrt5)/2,
\]
and $\widehat{C'}$ has a strict boundary pair. At every vertex with two children in $C$, neither child subtree in $\widehat{C'}$ has order one less than a power of two. The conclusion imposes no constraint on the positions of the original branches in $C$.
\end{theorem}
\begin{proof}
Use weight $z=1+|D|$ for a constructed core $D$. At every recursive stage maintain $z\ge6$, with neither $z$ nor $z+1$ a power of two. Maintain both boundary orders, with the special leaf last in the negative one. Replace a terminal by a rooted path of five vertices, keeping the original terminal at its lower end. Its weight is six and both orders are consecutive. This amounts to four subdivisions on its incoming edge once attached, since the input root is not terminal.

At an original unary vertex prepend between one and four vertices to the child construction, the top one being the original vertex. Choose a resulting weight avoiding powers and their predecessors. Among four consecutive integers starting at seven or later at most two are excluded. Consecutive placement preserves both orders and the last special leaf.

At a split let the child weights be $x,y$, ordering them so that
\[
                    P(x)+y=\min\{P(x)+y,x+P(y)\}.
\]
Put $g=P(x)-x\ge2$. Add $L=g+j$ unary vertices to the second child edge, with $j$ chosen from $2,3,4,5$. Require $y+L$ to be nondyadic and the new weight $z=P(x)+y+j$ to avoid powers and their predecessors. The first test forbids at most one choice and the second at most two, since the four consecutive candidates lie above six. Theorem~\ref{thm:join379} applies with $p=P(x)$. At this split the completed child orders are $2x-1$ and $2(y+L)-1$. Neither has the excluded form. The construction on higher edges does not change either order.

For the size bound use the increasing function $W$ in the proof of Theorem~\ref{thm:fibonacci-padding}. There $W(t+1)\le W(t)+1$ and
\[
 W(\min\{P(x)+y,x+P(y)\})\le W(x)+W(y).
\]
Hence the potential $W(z)+5$ at a split is at most the sum of the child potentials. At a unary vertex it increases by at most four, and each terminal contributes the constant $W(6)+5$. Thus $W(z)=O(n)$. Since $W(2^k+1)=F_{k+3}$, the claimed bound follows. The observation on full binary completion proves the strict assertion.
\end{proof}

\subsection{Short arms and adjacent branches}

\begin{theorem}[Chains with short local lengths]\label{thm:short380}
Begin with any two-arm fork of order at least ten. Apply any finite sequence of the branch additions of Theorem~\ref{thm:propagate379} with
\[
               1\le b\le15,\qquad L\ge0,\qquad b+L\ge2.
\]
The resulting core satisfies $\mathcal R_8$. Its full binary completion, also after any unary trunk is prepended to the core, has template complexity two.
\end{theorem}

\begin{proof}
Read the pairs $(b,L)$ from the root towards the fork. Induct on their number, using Lemmas~\ref{lem:positive-flexible-y} and~\ref{lem:negative-flexible-y-complete} for the empty word. Set $p=1$ for a positive order and $p=0$ for a negative one. Fix a requested root index $p\le t\le p+7$. If the first pair satisfies $b+L>t-p$, Theorem~\ref{thm:propagate379} applies with width eight to the inductively ordered remainder, since $D_b\le8$.

For the other requests we give a finite certificate. A pair contributes a branch of sign $-1$, its simple arm ending in sign $+1$, and $L$ neutral vertices continuing towards the fork. The exit vertex is the last neutral vertex on this connector, or the branch itself when $L=0$. Join it to the next root. Encode every $L\ge9$ by nine, including only eight of those neutral vertices in the certificate.

A successful prefix on $N$ vertices has a permutation of $[0,N-1]$ with root index $t$, dyadic edge differences and nonzero signs alternating from $2p-1$. Its exit index $x$ satisfies
\[
                      N+j-x\ \text{is a power of two}
\]
for a recorded $j\in[p,p+7]$ on an ordinary exit. Place the remaining core above this interval using index $j$ by induction. On an encoded long exit the record instead requires $j=0$. Place the remaining one or more neutral vertices consecutively starting at $N$, then use index $p$ on the remaining core. The final join has length $1+p$. In both cases the prefix has equally many signs of each kind, so concatenation preserves alternation.

The following are the counts in the certificate. Start with every first pair satisfying $b+L\le t-p$. Each unresolved request is continued by each of the 149 possible encoded pairs, or terminated by a fork. No unresolved request ends in a long connector.
\[
\begin{array}{c|r|r|r}
\text{pairs read}&\text{requests}&\text{successful prefixes}&\text{unresolved}\\ \hline
1&154&0&154\\
2&22946&22807&139\\
3&20711&20709&2\\
4&298&298&0
\end{array}
\]
For a fork at an unresolved request, reduce each arm of length at least ten to ten or eleven of the same parity. Sort the reduced lengths $d\le c$, retaining the identity of each arm. There are fifty possibilities with $1\le d\le c\le11$ and $d+c\ge9$. For each, a complete permutation is supplied, including a special leaf on a fork arm in the negative case. Each reduced arm of length at least ten contains a consecutive edge with indices $m-h,m-h-1$, where $m$ is the maximum index and $h\in\{0,2\}$. The offsets are distinct when both arms require marks.

To restore both arms while both need more vertices, replace each marked edge by a path through the two endpoints translated by four, in the same order. This fills the next four indices and preserves both marks relative to the new maximum. When just one arm needs $2s>0$ vertices, insert, from the higher endpoint towards the lower,
\[
             m+2,m+4,\ldots,m+2s,m+2s-1,m+2s-3,\ldots,m+1 .
\]
Both exterior differences equal $h+2$. All inserted vertices are neutral, including when the marked edge leads to the special leaf. The root index and all nonzero signs are preserved.

The supplementary directory \texttt{anc/binary380} contains the prefix and fork permutations in \texttt{orders.txt} and \texttt{ends.txt}. The verifier \texttt{check380.py} reconstructs the request sets, edges, signs, joins and marks directly. This completes the induction. Consecutive trunk placement preserves the boundary pair. Theorem~\ref{thm:full-core-reduction} and the presence of a fork give the assertion on template complexity.
\end{proof}

In particular one can alternate $(2,0)$ and $(1,1)$ arbitrarily often, interspersing any number of pairs $(15,0)$. The width supplied by a single application of Theorem~\ref{thm:propagate379} at either short pair would be only two.

\subsection{Arbitrarily long runs of unit arms}

Call $(1,0)$ a unit step. Read the pairs from the root towards the terminal fork. A run means a maximal nonempty string of unit steps.

\begin{theorem}[Unit steps in chains]\label{thm:runs381}
Start with a two-arm fork of order at least ten and use any finite word of branch additions with $1\le b\le15$ and $L\ge0$. Immediately before each run that does not start the word, require
\[
                        L\ge1,\qquad b+L\ge6
\]
on the preceding pair. There is no bound on the number or lengths of the runs. The full binary completion has template complexity two, also with any unary trunk prepended to the core. If the word does not start with a unit step, the core before prepending the trunk satisfies $\mathcal R_8$.
\end{theorem}

\begin{proof}
Use the conventions of Theorem~\ref{thm:short380}. Suppose that a run of length $r$ leads to a component with root available at $p$ for sign choice $p$. On the $r$ consecutive pairs of positions $(2i,2i+1)$, $0\le i<r$, put a branch at $2i+p$ and its terminal at $2i+1-p$. Traversing the pairs in order gives root position $p$ and a join of length two to the component. For $r\ge4$ we can prescribe any root position
\[
                            p+2a,\qquad 0\le a\le3.
\]
Indeed traverse the pair indices by a Hamiltonian path from $a$ to $r-1$, or to $r-2$ if $a=r-1$. Lemma~\ref{lem:complete-dyadic-endpoints} applies since one endpoint is extreme. The branch differences are doubled dyadic differences, and the final join has length two or four. Pair placement preserves the required alternation.

We prove the width assertion by induction on the number of pairs in a word starting with an ordinary (nonunit) pair, including the empty word as base. Words without units are covered by Theorem~\ref{thm:short380}. Otherwise read ordinary pairs by the proof of that theorem, stopping immediately before reading the pair preceding the first run. If an ordinary prefix has already succeeded, its remaining word starts with an ordinary pair and induction applies. This includes success by the single-pair propagation theorem. Thus on stopping we have either an empty prefix with one of the sixteen initial requests $(p,t)$, or one of the $154+139+2$ unresolved requests of the earlier certificate.

Append the pair preceding the run to this pending prefix. There are 125 possible encoded choices (connector lengths at least nine are encoded by nine). The following finite calculation covers all $311\cdot125=38875$ requests. The file \texttt{main.txt} supplies a successful prefix in the sense of Theorem~\ref{thm:short380}, including either zero or one step of the run. For a long connector it includes no unit step and uses the earlier neutral continuation with run root $p$. Otherwise the recorded exit request is $j\in\{p,p+2,p+4,p+6\}$. The component beyond the entire run has width eight by induction, since the run is maximal. Hence if $j=p$ or at least four unit steps remain, the pair construction above supplies the requested continuation, using the component itself when no steps remain and $j=p$.

For $j>p$ with fewer than four steps remaining, replace the whole prefix by the corresponding permutation in \texttt{short.txt}. These 155 records include the entire run and request an index in $[p,p+7]$ directly on the component beyond it. The verifier \texttt{check381.py} in \texttt{anc/binary381} reconstructs all pending requests from the preceding certificate and checks both tables, including the short cases with zero steps remaining. This proves the induction.

An initial run can now be placed in natural pair order for both signs. Consecutive trunk placement preserves the resulting boundary pair. Apply Theorem~\ref{thm:full-core-reduction} and use the fork to exclude a path.
\end{proof}

\subsection{Adjacent branches and the parity of the arm lengths}

For $p=1$ use a positive order and for $p=0$ a negative order. Write
\[
                          J_p=\{p,p+2,p+4,p+6\}.
\]
Restricting the requested positions to $J_p$ allows a unit step to follow another branch with no intervening unary vertex.

\begin{theorem}[Chains with paired even arms]\label{thm:paired382}
Begin with a terminal two-arm fork of order at least ten. Read the branch additions from the root towards this fork, with $1\le b\le15$ and $L\ge0$. Suppose that
\begin{enumerate}
\item whenever $L>0$ we have $b+L\ge3$,
\item every maximal consecutive string of pairs with $L=0$ and $b$ even has even length.
\end{enumerate}
Every position in $J_p$ is available at the root for each sign choice $p$. The full binary completion has template complexity two, also after prepending any unary trunk to the core.
\end{theorem}

\begin{proof}
Group consecutive even arms with zero connectors in pairs, starting at the beginning of each such string. The allowed groups are
\[
 (b,0)\quad(b\text{ odd}),\qquad
 ((b,0),(c,0))\quad(b,c\text{ even}),\qquad
 (b,L)\quad(L\ge1,\ b+L\ge3).
\]
As in Theorem~\ref{thm:short380}, code $L\ge9$ by nine. There are $8+49+134=191$ choices. Induct on the number of groups. The empty word follows from Lemmas~\ref{lem:positive-flexible-y} and~\ref{lem:negative-flexible-y-complete}.

Start with the eight requests $(p,t)$ with $t\in J_p$. For each request read one group. Seek a prefix permutation with root $t$, alternating signs from $2p-1$ after deletion of zeros, and dyadic edge differences. If $N$ indices are used and the exit vertex has index $x$, require
\[
                         N+j-x\text{ dyadic},\qquad j\in J_p.
\]
For an encoded long connector include just eight of its vertices and require $j=0$ instead. In that case place all remaining connector vertices consecutively and use index $p$ on the remaining word. This gives a last join of length $1+p$. In the ordinary case place the remaining word immediately above the prefix with relative root $j$. Both continuations exist by induction, since the cut is between groups. Each branch in the prefix contributes one sign of each kind, so concatenation preserves alternation.

The finite check uses the following counts. A request still open after a row is continued by each of the 191 groups, or by the terminal fork if the word ends there.
\[
\begin{array}{c|r|r|r}
\text{groups read}&\text{requests}&\text{prefix permutations}&\text{still open}\\ \hline
1&1528&1475&53\\
2&10123&10084&39\\
3&7449&7430&19\\
4&3629&3629&0
\end{array}
\]
No open request contains an encoded long connector. For each of the $111$ open requests the fifty reduced forks of Theorem~\ref{thm:short380} have complete permutations with the same marked edges required there. Its two-arm restoration argument preserves $t$ and all signs. The files \texttt{orders.txt} and \texttt{ends.txt} in \texttt{anc/binary382} record the permutations in the format of that theorem. The verifier \texttt{check382.py} generates the groups, reconstructs every row and checks the permutations, exits and marks. This finishes the induction. The indices $p$ give the boundary pair, preserved by consecutive trunk placement. Theorem~\ref{thm:full-core-reduction} and the fork give the claimed complexity.
\end{proof}

In particular, with all connectors zero, one may mix arbitrary odd arm lengths up to fifteen and arbitrary adjacent pairs of even arm lengths up to fourteen. There is no restriction on how many unit arms follow such a pair.

\begin{proposition}[Parity obstruction for a prefix]\label{prop:cut382}
Consider a nonempty prefix consisting entirely of branches with zero connectors. Suppose its permutation has the alternating signs used above and admits an ordinary exit with both the initial root index and the requested continuation index congruent to $p$ modulo two, the latter index being nonnegative. Then the number of even arms in the prefix is even.
\end{proposition}
\begin{proof}
Successive branches on the spine both have negative sign. Their indices cannot differ by one, since a positive sign must intervene. Hence their dyadic differences are even. In particular the exit branch has index $x$ of the same parity as the initial root. The join $N+j-x$ cannot equal one for $p=1$, since $j\ge1$. For $p=0$ the last nonzero sign of the prefix is positive, so $x<N-1$ and again the join exceeds one. Thus $N+j-x$ is even and $N$ is even. Each branch contributes $1+b$ vertices, proving the assertion.
\end{proof}

This obstruction concerns the prescribed cut.

\subsection{Changing parity at a cut between adjacent branches}

For $p,q\in\{0,1\}$ put
\[
                 J_p(q)=\{p+q,p+q+2,p+q+4,p+q+6\}.
\]
Here $p=1$ specifies a positive order and $p=0$ a negative one. The bit $q$ records the displacement of the root parity from $p$.

\begin{proposition}[Parity transfer]\label{prop:transfer383}
Suppose a nonempty prefix with all connectors zero has the alternating signs of Theorem~\ref{thm:paired382}, root index $t$ and an ordinary dyadic join to relative index $j\ge p$. If $e$ of its arms have even length, then
\[
                         j\equiv t+e\pmod2.
\]
\end{proposition}
\begin{proof}
As in Proposition~\ref{prop:cut382}, the exit branch index $x$ has the parity of $t$ and $N+j-x$ is even, where $N$ is the prefix order. Since $N=\sum(1+b)$ has parity $e$, the formula follows.
\end{proof}

\begin{theorem}[Chains with parity changes]\label{thm:switch383}
Take a terminal two-arm fork of order at least ten and a word of branch additions read from the root towards the fork. Require $1\le b\le15$, $L\ge0$, and $b+L\ge3$ whenever $L>0$. Starting with a bit $q_0$, read the word according to the following rules.
\begin{enumerate}
\item At a zero connector change the bit if and only if $b$ is even.
\item At a positive connector set the bit to zero. If $L\ge11$, one may instead set it to one.
\item A unit step $(1,0)$ requires incoming bit zero. It cannot immediately follow $(2,0)$ or a pair with $L>0$ and $b+L<5$.
\end{enumerate}
If such a reading exists, every index in $J_p(q_0)$ is available for sign choice $p$. No final bit is prescribed. For $q_0=0$ the full binary completion, with any unary trunk prepended to the core, has template complexity two. For $q_0=1$ the same conclusion holds with at least two unary trunk vertices.
\end{theorem}

\begin{proof}
Fix a reading. Induct on the number of pairs, using the two fork lemmas of Theorem~\ref{thm:short380} for the empty word. In particular the largest requested positive index is eight. Begin with any $t\in J_p(q_0)$. Use the prefix convention of Theorem~\ref{thm:short380}. When a prefix ends with an ordinary exit, require its recorded index $j$ to belong to $J_p(q)$ for the outgoing bit $q$. The remaining word admits the restricted reading starting with $q$. Deleting the preceding pairs can only remove a restriction on its first unit step. Thus induction supplies the order at $j$. The prefix has equal numbers of the two signs, so the continuation has the correct alternation.

For $L\ge9$ encode the connector by nine and include its first eight vertices in the prefix. The recorded join goes to relative position zero. Let $r=L-8$ and let the remaining connector occupy $[N,N+r-1]$, where $N$ is the prefix order. For outgoing bit zero use consecutive order and continue at relative index $p$ of the suffix. For outgoing bit one we have $r\ge3$. For a negative order use consecutive order and continue at relative index one. For a positive order exchange the last two connector positions and continue at relative index two. The first connector position remains $N$, the changed internal jumps have lengths two and one, and the last join has length four. Thus a single encoded record covers both permitted choices.

For completeness the finite certificate starts with all sixteen $(p,t)$, recovering $q_0$ from $t-p$ modulo two. For each pending request append every permitted encoded pair, applying the rules above. No encoded long connector remains pending. The counts are
\[
\begin{array}{c|r|r|r}
\text{pairs read}&\text{requests}&\text{prefix permutations}&\text{still open}\\ \hline
1&2376&2226&150\\
2&22274&22159&115\\
3&17046&17022&24\\
4&3555&3547&8\\
5&1184&1178&6\\
6&888&888&0
\end{array}
\]
At each of the $303$ open requests the word may end. For each ending the fifty reduced forks have complete permutations with the marks of Theorem~\ref{thm:short380}. Its restoration argument extends these to all fork lengths under consideration. The supplementary directory \texttt{anc/binary383} contains \texttt{orders.txt}, \texttt{ends.txt} and \texttt{check383.py}. The verifier reconstructs the admissible continuations, checks every edge, sign, exit and mark, and verifies the displayed cover. This completes the induction.

For initial bit zero use the boundary positions $p$. For initial bit one prepend two unary vertices. In the negative order place these at zero and one in descent order and use relative index one on the old core. In the positive order place them at one and zero in descent order and use relative index two. The joins have lengths two and four respectively. Both boundary orders are now available, and any further trunk can be prepended consecutively. Theorem~\ref{thm:full-core-reduction} and the fork give the asserted complexity.
\end{proof}

For example, with all connectors zero, the arm sequence
\[
                 2,\ 3,\ 4,\ \underbrace{1,\ldots,1}_{r},\ 6
                 \qquad(r\ge1)
\]
admits initial bit zero. The first and third branches change the bit before the run, and the last change needs no compensation. The isolated even arms violate the pairing hypothesis of Theorem~\ref{thm:paired382}, and the unit run follows a zero connector. More generally, in a word with all connectors zero and initial bit zero, each unit step must be preceded by an even number of even arms and cannot immediately follow an arm of length two. These are sufficient conditions for this construction.

\subsection{An unrestricted first arm and a sparse boundary obstruction}

In a positive order call a root position $t$ accessible if $t+1$ is a power of two. An attachment at the top of a core can give both templates even when no accessible positive order survives.

\begin{theorem}[An unrestricted first arm]\label{thm:first384}
Let $C$ have an accessible positive order and a negative order with root at zero. At a new branch $v$ attach a simple arm of any length $b\ge1$ and $C$ as the other child component. Prepend any number $k\ge0$ of unary vertices above $v$. The resulting core has both signed orders, and its full binary completion has template complexity two.
\end{theorem}
\begin{proof}
Write $M=b+k$. For the positive order put $v$ at $M$ and $C$ above $M$. Its joining difference is one plus its relative root index. In descending coordinates from $v$, partition $[1,M]$ into paths of lengths in vertices $b,k$, each entered from zero by a dyadic jump. For $k=0$ use consecutive positions. Otherwise use part 3 of Lemma~\ref{lem:part375}, interchanging the two sizes if necessary since neither endpoint is prescribed. Use one path for the arm and the other from $v$ up the trunk. The arm terminal below $v$ and the negative sign at $v$ precede the positive order of $C$.

For the negative order put $v$ at $M-1$, the simple terminal at $M$, and the negative order of $C$ starting at $M+1$ with its root first. The join has length two. In descending coordinates from $v$ partition $[1,M-1]$ into a list $B$ of size $b-1$ ending at one and a list $A$ of size $k$, both entered from zero. Use $B$ for the internal arm vertices and $A$ for the trunk. The last arm jump from $M-2$ to $M$ has length two. When $b=1$ omit $B$, join the terminal directly and take $A$ consecutively. When $k=0$ and $b>1$ traverse $[1,b-1]$ ending at one, starting at two if possible, by Lemma~\ref{lem:complete-dyadic-endpoints}. For positive list sizes part 3 of Lemma~\ref{lem:part375} applies except at $(b,k)=(3,1)$. In this exception use trunk index zero, $v$ at one, the arm at $2,3,4$ in order and $C$ starting at five. In all cases the first two nonzero signs are minus and plus, followed by the negative order of $C$. Theorem~\ref{thm:full-core-reduction} supplies both templates, and the branch excludes a path.
\end{proof}

\begin{corollary}[A simple arm followed by unit steps]\label{cor:unit384}
For any $b,d,c\ge1$ and $r\ge0$, take a terminal fork with arms $d,c$ and precede it, in root-to-fork order, by
\[
                           (b,0),(1,0)^r .
\]
The full binary completion has template complexity two. Arbitrary unary subdivisions along the spine between consecutive branches and any unary trunk above the first branch are allowed.
\end{corollary}
\begin{proof}
Start at the fork using Lemma~\ref{lem:signed-one-branch}. Prepending a unary vertex at zero preserves the two access conditions by shifting the old order up one. For a unit step put the branch and its terminal respectively at $1,0$ in the positive order and $0,1$ in the negative order. Shift the old orders up two. The positive join has length one plus the old relative root index and the negative join has length two. These operations preserve the required signs. Apply Theorem~\ref{thm:first384} at the first branch.
\end{proof}

\begin{theorem}[Sparsity of accessible positive orders]\label{thm:sparse384}
In Corollary~\ref{cor:unit384} take no trunk or subdivisions. Fix even $b$ and even $d+c$. Among $0\le r\le R$ the number admitting an accessible positive order is
\[
                 O_{b,d,c}\bigl((1+\log(R+2))^{b+d+c-2}\bigr).
\]
Thus even for fixed terminal forks of arbitrarily large order the accessible positive condition can fail for a set of run lengths of density one.
\end{theorem}
\begin{proof}
Write $n=2r+b+d+c+2$, which is even. In an accessible order the first branch has odd index $t$, since a negative sign cannot start the order. All branches have odd indices by the argument of Proposition~\ref{prop:cut382}. Delete the branch positions from the interval of indices. Each resulting gap, including the two exterior gaps, contains exactly one positive terminal. Consequently every gap except the last contains an even number of neutral vertices, and the last contains an odd number. Gap sizes are at most $H+1$, where $H=b+d+c-3$ is the total number of neutral vertices.

There are $b-1$ neutral vertices on the first arm. If one lies in the last gap, its index $a$ is within $H+1$ of $n-1$. Otherwise some earlier gap contains an odd number of these vertices and hence also a neutral vertex of the terminal fork. Choose indices $a,z$ of the two kinds in that gap. The last gap contains a fork neutral vertex of index $y$. We have $|a-z|,|n-1-y|\le H+1$. The path between the two fork neutral vertices has length at most $d+c-2$.

In either case $n$ is the sum of $t+1$, at most $b-1$ signed powers of two along the first arm, at most $d+c-2$ signed powers along the fork, and an integer of magnitude at most $2(H+1)$. Indeed in the second case use
\[
 n=(t+1)+(a-t)+(z-a)+(y-z)+(n-1-y).
\]
All powers are at most $n$. Counting the possible exponents and signs gives the bound since $n$ determines $r$.
\end{proof}

\begin{proposition}[Exact test for the smallest fork]\label{prop:exact384}
For $b=2$ and $d=c=1$ without subdivisions or trunk, an accessible positive order exists exactly when $n=2r+6$ is a sum of two powers of two, allowing repetition.
\end{proposition}
\begin{proof}
The sole neutral vertex is in the last gap, at $n-1$ or $n-2$. In the former case $n=(t+1)+(n-1-t)$ is a sum of powers. In the latter case $n-2-t$ is odd and dyadic, so $t=n-3$ and $n=(t+1)+2$.

Conversely write $n=P+Q$ with powers $P\ge Q\ge2$ and set $t=P-1\ge3$. Place the first arm at $n-1,n-2$ in that order. Place the spine on the odd indices from one through $n-3$, starting at $t$ and ending at one. After subtracting one and dividing by two, Lemma~\ref{lem:complete-dyadic-endpoints} applies because one endpoint is extreme. Put the two fork terminals at zero and two. At each intermediate spine index $x$ put its terminal at $x+1$ for $x<t$ and $x-1$ for $x>t$. These fill exactly the even indices from four through $n-4$. All jumps are dyadic and the signs alternate up to the last neutral position.
\end{proof}

\subsection{Four unrestricted arms before a continuation}

We now allow several arbitrary arm lengths before a core with the two access conditions of Theorem~\ref{thm:first384}. The new root need not retain either condition. This distinction matters even for a single arm by Theorem~\ref{thm:sparse384}.

A prefix consists of $q$ branches in a chain, each with a simple side arm of positive length. The last branch is joined to the root of the continuation. A trunk consists of unary vertices above the first branch. An internal connector consists of unary vertices between two consecutive prefix branches. Arm lengths are always listed from the root towards the continuation unless specified otherwise.

\begin{theorem}[Four unrestricted initial arms]\label{thm:four386}
Suppose a nonempty core $C$ has a positive order with root at $j$ for some dyadic $j+1$, and a negative order with root at zero. Prepend any one of the following prefixes.
\begin{enumerate}
\item Two branches with arbitrary trunk and arbitrary internal connector.
\item Three branches with at most one nonempty path among the trunk and the two internal connectors.
\item Four branches with empty trunk and empty internal connectors.
\end{enumerate}
In all three cases the side arms have arbitrary positive lengths. Except for the three adjacent branches with arms $(1,1,2)$ and empty trunk, the resulting core has both signed orders and its full binary completion has template complexity two. The exceptional prefix also works if $C$ has a positive order rooted at one and a negative order rooted at one, two or three.
\end{theorem}

\begin{proof}
Let $m$ be the number of prefix vertices. Use descending coordinates $x=1,\ldots,m$ representing indices $m-x$, and place the continuation starting at index $m$. If the last branch has coordinate $x$, the joining difference to relative index $j$ is $x+j$. Write $p=1$ for the positive construction and $p=0$ for the negative one. Require $x=1$ for $p=1$ and $x$ dyadic for $p=0$. These suffice for the stated boundary data. In increasing coordinate order the signs must alternate starting with $1-2p$. Reversing them gives $q$ pairs starting with $2p-1$, exactly the sequence required before the continuation. The special leaf in the negative construction belongs to the continuation.

\paragraph{Four lists.}
Read the chain backwards from the continuation. Each branch contributes its own coordinate, denoted by $B$, followed by the list for its arm, from the branch outwards. A connector or trunk is read towards the original root. Number the four lists from zero. The following strings specify the order in which coordinates are recorded. A digit denotes the whole corresponding list.
\[
\begin{array}{c|c|l|r}
\text{type}&\text{string}&\text{lists other than arms}&\text{rows per sign}\\ \hline
2&B02B13&2\text{ connector},\ 3\text{ trunk}&4384\\
3&B0B1B23&3\text{ trunk}&3951\\
4&B0B1B2B3&\text{none}&3569\\
5&B03B1B2&3\text{ connector}&3951\\
6&B0B13B2&3\text{ connector}&3951
\end{array}
\]
Thus the digits outside the arms may specify empty lists. On deleting the arm lists, the remaining string describes a path. Each arm must be entered by a dyadic jump from its own branch. Only the branches and the last entries of the arms carry nonzero signs.

\paragraph{Finite assertion.}
A list of target size at least six is active. With four active lists designate one by $g$ and one other by $f$. With three designate only $f$. With at most two designate neither. The other active lists are ordinary. For the finite assertion allow all designations. Each inactive list has its target size, each active list other than $f$ has size six or seven, and $f$ has size six through nine. Omit the tuple $(2,1,1,0)$ in types $3,5,6$.

For each such key and each sign there is a permutation satisfying the path, sign and exit requirements above. In addition, in the terminology of Lemma~\ref{lem:threepaths372}, $g$ contains a consecutive pair at offset six, $f$ one at offset four, and the ordinary active lists have pairs at distinct offsets selected from zero and two. These are edges internal to the lists, in either orientation.

The $39612$ witnesses in \texttt{anc/binary386/orders.txt} prove this finite assertion. Each row records the type, $p$, four initial sizes, $g,f$, four offsets and the permutation in the indicated string order. Missing designations and inactive offsets use $-1$. The verifier \texttt{check386.py} independently generates the keys, checks exact coverage without repetition and verifies every condition on the actual coordinates. In particular the counts in the table include all designations even for tied sizes.

\paragraph{Restoring the lengths.}
Let $L_i$ be the target sizes. With four active lists choose $g$ of smallest size. With at least three choose $f$ smallest among the three remaining active lists, using all three if there was no $g$. Break ties by list number. Put
\[
 a=\left\lfloor (L_g-6)/2\right\rfloor,\qquad
 b=\left\lfloor (L_f-2a-6)/4\right\rfloor,
\]
using zero for each expression whose designated list is absent. Start $f$ at size $L_f-2a-4b$ when present. For every other active list choose six or seven of the target parity. In particular $g$ starts at $L_g-2a$. Each ordinary target is at least its initial size plus $2a+2b$: when $f$ exists it is at least $L_f\ge6+2a+4b$, and parity gives the assertion.

For each of $a$ steps replace every marked edge at offset $h\in\{0,2,4,6\}$ by the path
\[
 m-h,\quad m+8-h,\quad m+7-h,\quad m-h-1
\]
or its reverse, using the current maximum $m$. These four paths exhaust the eight new positions, and the middle pairs retain their offsets at the new maximum. List $g$ is now complete. For each of $b$ steps use the three-list insertion of Lemma~\ref{lem:threepaths372}. It adds four positions to $f$ and two to each ordinary list, keeping the ordinary offsets and alternating the offset of $f$ between four and six. This completes $f$. Use the same lemma's four-position insertion while two ordinary lists still need growth, then its single-list insertion for any remaining even increment. If a designation is absent the corresponding stage is empty. Only neutral vertices were inserted. All old coordinates, charged signs, list endpoints and the exit coordinate are unchanged in descending coordinates. Thus the lifted orders work for all target lengths.

\paragraph{The exceptional prefix.}
In the seven-position case use the string $B0B1B2$ with sizes $(2,1,1)$. Omitting the exit condition, the possible last-branch coordinates are exactly $\{2,3,5\}$ for the positive sign and $\{3,5,6\}$ for the negative sign. This follows by checking the $7!$ permutations for the six edges and the six nonzero signs, as done by the verifier. In particular neither standard exit condition can hold. The following rows suffice for the alternative relative root indices:
\[
\begin{array}{c|c|c}
p&j&\text{coordinates}\\ \hline
1&1&(3,7,6,5,4,1,2)\\
0&1&(3,2,4,7,6,5,1)\\
0&2&(6,7,5,4,3,2,1)\\
0&3&(5,1,2,7,6,3,4)
\end{array}
\]
In each row $x+j$ is four or eight. Finally Theorem~\ref{thm:full-core-reduction} gives the templates and the presence of a branch excludes a path.
\end{proof}

\begin{corollary}[Four arbitrary arms followed by any unit run]\label{cor:run386}
Precede a terminal fork of any two positive arm lengths by any number of unit steps, and precede these by one to four arbitrary arms. Allow any number of unary vertices between the initial group and the rest, and between successive branches of the rest. Within the initial group allow the trunks and connectors of Theorem~\ref{thm:four386}, with an arbitrary trunk for one arm. Then the full binary completion has template complexity two.
\end{corollary}
\begin{proof}
The fork has the two access conditions by Lemma~\ref{lem:signed-one-branch}. Each unary vertex and each unit step preserves them by the construction of Corollary~\ref{cor:unit384}. Apply Theorem~\ref{thm:first384} or Theorem~\ref{thm:four386}.

For the exceptional initial group $(1,1,2)$ with no trunk or internal connectors, absorb the next unit step as a fourth branch if it is adjacent. If the next vertex is unary, absorb just this vertex instead. Recording it first and then the seven prefix entries in the preceding convention, use
\[
 (1,3,2,4,5,6,7,8)\quad\text{and}\quad(2,4,3,1,6,5,8,7)
\]
for the positive and negative signs respectively. The first coordinate now joins the remaining continuation. If a terminal fork follows immediately, use its positive root at one and its negative root at one by Lemmas~\ref{lem:positive-flexible-y} and~\ref{lem:negative-flexible-y-complete}, using negative root three instead for two unit arms. These are precisely the alternative joins just verified.
\end{proof}

\begin{corollary}[An unrestricted prefix before a parity-controlled chain]\label{cor:concat386}
Every chain satisfying Theorem~\ref{thm:switch383} with initial bit zero may be preceded by any prefix in Theorem~\ref{thm:four386}, including the exceptional one. The resulting full binary completion has template complexity two.
\end{corollary}
\begin{proof}
The positive index one belongs to $J_1(0)$, and both zero and two belong to $J_0(0)$. Thus the ordinary and exceptional exits are available.
\end{proof}

\subsection{Repeatable pairs of unrestricted arms}

The preceding construction allows at most four unrestricted arms at the top and does not prescribe the new root. We now prescribe that root at the cost of an arithmetic condition on the \emph{sum} of two arm lengths. This gives chains with arbitrarily many unbounded arms. Throughout this subsection $p=1$ denotes a positive order and $p=0$ a negative order. We require the continuation to admit index $p$ at its root for each sign, that is, to satisfy $\mathcal R_1$. Its special leaf in the negative order stays in the continuation.

Consider two successive branches $u,v$ with simple arms of lengths $a,b\ge1$, respectively, and no unary vertex between the branches. Their block consists of the two branches and the two arms. Put
\[
 N=a+b+2,\qquad P=2^{\lfloor\log_2(N-2)\rfloor},\qquad Q=N-P .
\]
Thus $2\le Q\le P+1$. A block order uses $[0,N-1]$, has dyadic edge differences and has its four nonzero signs in the order $(2p-1,1-2p,2p-1,1-2p)$. The branches have sign minus and the two arm terminals have sign plus.

\begin{lemma}[Two prescribed branch positions]\label{lem:pair387}
For every $(a,b)\ne(2,1)$ both block orders exist with $u$ at $p$ and $v$ at $P+p$. For $(2,1)$ even the positive block order with $u$ at one and $v$ unrestricted is impossible.
\end{lemma}
\begin{proof}
Write $A,B$ for the lists on the arms at $u,v$, in traversal order away from their branches. Use Lemma~\ref{lem:complete-dyadic-endpoints} for traversals of intervals. Every prescribed pair of distinct endpoints below includes an extreme of the interval. An interval with only one point is traversed at that point, overriding any instruction to use its second or penultimate point. Omit empty intervals. For $p=0$ the terminals must lie one in $(0,P)$ and one above $P$. For $p=1$ one terminal must be zero and the other must lie in $(1,P+1)$.

\paragraph{Case $a<P$.}
For $p=0$ put $A$ consecutively on $[1,a]$. For $B$ traverse $[a+1,P-1]$ from $P-2$ to $P-1$, then ascend from $P+1$ through $N-1$. For $p=1$ traverse $[2,a]$ from three to two and finish $A$ at zero. For $B$ traverse $[P+2,N-1]$ from $P+3$ to $P+2$ and descend from $P$ through $a+1$. Each transition has length one or two.

\paragraph{Case $a\ge P$, negative sign.}
Here $1\le b\le Q-2$ and $Q\ge3$. First suppose $b=Q-2$. Put $B$ consecutively on $[P+2,N-1]$. For $A$ use $1,P+1$ followed by the descending list from $P-1$ to two. The jump from one to $P+1$ has length $P$. If $Q=P+1$ and $b=P-2$, instead take $B$ from $2P$ down to $P+3$ and take $A$ to be $1,P+1,P+2$ followed by two through $P-1$ in ascending order. Here $P\ge4$ since the exceptional pair is excluded.

In all remaining cases put $e=\min(Q-1,P-1)$. Then $b+2\le e\le P-1$. Put $B$ consecutively on $[P+1,P+b]$. For $A$ ascend from one through $b+1$, traverse $[P+b+1,N-1]$ from $P+b+1$ to $P+e$, then traverse $[b+2,P-1]$ starting at $e$. Both joins have length $P$. The last traversal exists by choosing a different extreme as its endpoint if it is not a singleton.

\paragraph{Case $a\ge P$, positive sign.}
Now $P\ge4$. If $Q=3$ then $b=1$. Put $B=(P-1)$ and begin $A$ with $2,P+2,P$. Traverse $[3,P-2]$ from $P-2$ to four and finish at zero. For $P=4$ the traversal is empty and the last jump is directly from four to zero.

Assume $Q\ge4$. Write $H=[P+2,N-1]$. The following constructions cover the two longest possible second arms.
\begin{itemize}
\item If $b=P-1$, then $Q=P+1$. For $B$ traverse $[P+2,2P-2]$ from $P+3$ to $P+2$, then use two and zero. For $A$ ascend from three through $P-1$ and append $2P-1,2P,P$.
\item If $b=P-2$, traverse $[4,P]$ from $P-1$ to $P$ and append zero for $B$. For $A$ begin at two, traverse $H$ from $P+2$ to $P+3$ and finish at three.
\end{itemize}
Otherwise put $s=P-b\ge3$ and take $B$ from $P$ down through $s+1$. If $s=3$, start $A$ at three, traverse $H$ from $P+3$ to $P+2$ and append two and zero. If $s\ge4$, start $A$ at two, traverse $H$ from $P+2$ to $P+3$, traverse $[3,s]$ from three to four and append zero. In each construction the jumps across the high interval boundary have length $P$ or are among $1,2,4$. The lists partition the nonbranch positions, have respective lengths $a,b$, and meet the terminal conditions.

Finally, when $(a,b)=(2,1)$ the positive branch at one forces $v$ to be at three, since another minus cannot be adjacent. The terminal of $B$ must be two, as three cannot jump to zero. The arm $A$ would have to begin at four, at distance three from one.
\end{proof}

\begin{theorem}[Exact criterion for a consecutive two-branch block]\label{thm:repeat387}
Place the block before a continuation with root at relative index $p$, retaining all positions of the continuation by translation through $N$. Require the new root at $p$ as well. Such orders exist for both signs if and only if
\[
                N=2^i+2^j,\qquad i,j\ge1 .
\]
The exponents may agree. In particular, the criterion is independent of the split of $N-2$ into the two positive arm lengths.
\end{theorem}
\begin{proof}
The second branch must lie to the right of $p$, since two minus signs cannot be consecutive in the integer positions. If its position is $x$, the two joins have lengths $x-p$ and $N+p-x$. Both are dyadic and at least two. For the latter bound when $p=0$, the block ends in a positive sign after the second branch. Their sum is $N$.

Conversely, the larger of the two powers is exactly $P$: it is at most $N-2$, and twice that power exceeds $N-2$. Thus $Q$ is the other power. Lemma~\ref{lem:pair387} applies since $N$ is even. The two jumps have lengths $P,Q$ and the block contributes two complete alternating pairs.
\end{proof}

\begin{theorem}[Two ways to restore the boundary positions]\label{thm:bridge387}
For $(a,b)\ne(2,1)$ put $D(x)=2^{\lceil\log_2 x\rceil}-x$ for integers $x\ge1$. Use the branch positions of Lemma~\ref{lem:pair387} and a continuation satisfying $\mathcal R_1$. Each of the following insertions between the second branch and the continuation gives $\mathcal R_1$ again.
\begin{enumerate}
\item Insert a path of $L$ unary vertices, where
\[
              L\ge\max\{3,1+D(Q),1+D(Q-1)\}.
\]
For $L\ge3$ the bound is also necessary if the path occupies the next $L$ positions and the continuation uses relative root index $p$.
\item For even $N$ with $Q$ not dyadic insert $r$ unit steps, where
\[
                         r\ge 1+D(Q)/2 .
\]
This is the least positive run length for the consecutive-pair placement with branch offsets $p$ in the pairs and relative continuation root $p$. If $Q$ is dyadic any run length, including zero, works.
\end{enumerate}
\end{theorem}
\begin{proof}
In the first case number the path block from zero. The first jump to position $h$ has length $Q-p+h$. Thus the least possible $h$ is $D(Q-p)$, proving necessity. Start there. If $h<L-1$ finish at $L-1$. If $h=L-1$ finish at $L-2$ for $p=0$ and at $L-3$ for $p=1$. One endpoint is extreme, so Lemma~\ref{lem:complete-dyadic-endpoints} gives the traversal. The final join to the continuation has length $1+p$, two or four. Unary vertices contribute no signs.

For the second case place a branch and its terminal at relative positions $2i+p,2i+1-p$ in each pair $0\le i<r$. Enter pair $h=D(Q)/2$ first. The jump is $Q+2h$, the smallest possible dyadic jump to any pair. Traverse the pair indices from $h$ to $r-1$ or, if $h=r-1$ and $r>1$, to $r-2$. Use the singleton for $r=1$. Dyadic differences double along the spine, and the last join has length two or four. Each pair contributes the correct signs independently of traversal order. If $Q$ is dyadic use $h=0$ for a nonempty run and otherwise apply Theorem~\ref{thm:repeat387}.
\end{proof}

\begin{corollary}[Chains of independently chosen pairs]\label{cor:chains387}
Start with a terminal fork of any two positive arm lengths. Prepend any finite sequence of the two-branch blocks above, choosing the direct join or either permitted insertion independently at each step. The full binary completion has template complexity two, also with any unary trunk. In particular one may choose an arbitrary number of pairs $(a_i,b_i)$ with
\[
                a_i+b_i=2^{s_i}-2,\qquad s_i\ge2,
\]
with no connector, no upper bound on the $s_i$ and no relation between successive splits.
\end{corollary}
\begin{proof}
The fork satisfies $\mathcal R_1$ by the explicit positions in Lemma~\ref{lem:signed-one-branch}. The two theorems preserve $\mathcal R_1$ at every step. An initial unary trunk placed consecutively joins the old root by length $1+p$. Apply Theorem~\ref{thm:full-core-reduction}; the fork excludes a path.
\end{proof}

For instance the pairs $(1,2^{s_i}-3)$ may be concatenated in any order. The direct criterion concerns the specified division into consecutive blocks. It is not an obstruction to signed orders in which the blocks interleave. The programs in \texttt{anc/binary387} test the constructions independently of the finite prefix certificates.
 
\subsection{Interleaving two arms with a continuation}

The sum condition in Theorem~\ref{thm:repeat387} disappears when the arms may pass around the continuation. In fact only a positive order of the continuation will be used. The special leaf for the negative order will lie on the second arm.

\begin{lemma}[Two paths with four fixed ends]\label{lem:tails388}
For $x,y\ge6$ partition $[0,x+y-1]$ into two dyadic paths of orders $x,y$, from zero to one and from two to three respectively. Such a partition always exists. Moreover one may require the edge $\{4,5\}$ on the first path if $x\ge8$, or the edge $\{6,7\}$ on the second if $y\ge7$, with the two requirements taken separately.
\end{lemma}
\begin{proof}
The table gives the initial paths. In each row the top four positions form two consecutive pairs, one edge of each path, at offsets zero and two from the maximum. The three groups of rows correspond to no extra requirement, the first edge requirement and the second edge requirement.
\[
\begin{array}{cc|l|l}
x&y&0\ \text{to}\ 1&2\ \text{to}\ 3\\ \hline
6&6&0,4,6,8,9,1&2,10,11,7,5,3\\
6&7&0,8,6,10,9,1&2,4,12,11,7,5,3\\
7&6&0,8,6,10,9,5,1&2,4,12,11,7,3\\
7&7&0,4,8,12,13,5,1&2,6,10,11,9,7,3\\ \hline
8&6&0,4,5,13,12,8,9,1&2,6,10,11,7,3\\
8&7&0,4,5,6,14,13,9,1&2,10,8,12,11,7,3\\
9&6&0,4,5,7,6,14,13,9,1&2,10,8,12,11,3\\
9&7&0,4,5,6,8,12,13,9,1&2,10,14,15,11,7,3\\ \hline
6&7&0,8,10,9,5,1&2,6,7,11,12,4,3\\
6&8&0,4,12,13,5,1&2,6,7,8,9,10,11,3\\
7&7&0,4,8,12,13,5,1&2,6,7,9,10,11,3\\
7&8&0,4,8,12,11,9,1&2,10,14,13,5,6,7,3
\end{array}
\]
Choose the row in the desired group matching the two parities. While both paths need growth, insert the translate by four of each marked pair between its endpoints in the same orientation, marking the new pairs. When just one path needs $2s$ more positions and the current maximum is $m$, insert
\[
        m+2,m+4,\ldots,m+2s,m+2s-1,\ldots,m+1
\]
with the descending part using the odd offsets only, from the larger marked endpoint to the smaller, reversing as needed. The exterior jumps are both two or both four. The marked pairs never touch the required low edges. This proves the lemma.
\end{proof}

\begin{theorem}[Two arms around a positive continuation]\label{thm:wrap388}
Let $C$ be a core of order $K$ having a positive order rooted at index one. Prepend two adjacent branches with arms $a,b\ge7$ in root-to-continuation order. Let $T$ be a power of two with $G=T-K-4\ge0$. Any of the following conditions gives $\mathcal R_1$ for the resulting core:
\[
 G=0,\qquad G\ge4\ \text{and}\ a\ge G+9,\qquad
 G\ge2\ \text{and}\ b\ge G+8 .
\]
In particular for $K=2^k-4$ there is no further restriction on either arm, even when $a+b+2$ is odd or has arbitrarily many nonzero binary digits.
\end{theorem}
\begin{proof}
Write $(x,y)=(a-1,b-1)$ for the positive construction and $(x,y)=(a-1,b)$ for the negative one. First suppose $G=0$. Use the two paths of Lemma~\ref{lem:tails388} translated by $T$. Call these paths $A,B$, oriented from $T$ to $T+1$ and from $T+2$ to $T+3$.

For the positive order use branches one and three. Put the positive order of $C$ on $[4,K+3]$, with root five. Traverse $A$ backwards and finish the first arm at zero. Traverse $B$ backwards and finish the second arm at two. The four outside jumps of the paths are $T$. The signs below $C$ are $+,-,+,-$.

For the negative order use branches zero and two. Put the same positive order of $C$ on $[3,K+2]$, with root four. Traverse $A$ forwards and finish at one. Traverse $B$ forwards and append the special leaf at $T-1$, a jump of four. Thus the second arm has $b$ original vertices and its terminal becomes neutral. Below $C$ the signs are $-,+,-$, and the special leaf follows all signs of $C$. Both constructions have spine jumps two and use every position once.

Now use coordinates relative to $T$ for the paths. In the positive construction the extra positions to be filled are $[-G,-1]$. In the negative construction they are $[-G-1,-1]$, including the special leaf.
\begin{itemize}
\item If $G\ge4$ and $a\ge G+9$, reduce $x$ by $G$ and require the edge $\{4,5\}$. Replace it by a traversal from four through $G$ extra positions to five, entering at $-4$ and leaving at $-3$, with both outside jumps eight. For positive signs use $[-G,-1]$. For negative signs use $[-G-1,-2]$ and keep the special leaf at $-1$, except when $G=4$. In that case use $[-4,-1]$ and put the special leaf at $-5$, joined from three by a jump of eight. These choices avoid the forbidden middle pair of Lemma~\ref{lem:complete-dyadic-endpoints}.
\item If $G\ge2$ and $b\ge G+8$, reduce $y$ by $G$. For positive signs require the edge $\{6,7\}$ and replace it by a traversal of $[-G,-1]$ from $-2$ to $-1$ between six and seven. For negative signs simply append $-1,-2,\ldots,-G-1$ after three, with the last vertex special.
\end{itemize}
The size assumptions give the required marked edges and all inserted vertices other than the special leaf are neutral. This proves the assertion.
\end{proof}

For example take any two-arm fork of order $2^k-4$ with $k\ge3$. The positive position one is available by Lemma~\ref{lem:positive-flexible-y}. Choosing $a=7$ and $b=2^h-10$ for $h\ge5$ gives block size $2^h-1$. In the positive order even the continuation lies between the terminals of the two arms and their internal paths. The consecutive-block necessity of Theorem~\ref{thm:repeat387} therefore does not extend to orders with this interleaving.

\subsection{Moving the two branch positions together}

A different way to avoid the arithmetic restriction keeps the blocks consecutive but allows both root positions to move. Say that a core admits shift $t$ if for each $p\in\{0,1\}$ it has the signed order of type $p$ with root at $t+p$. The signs may use different permutations. Shift zero is exactly $\mathcal R_1$.

\begin{lemma}[All common shifts of two branches]\label{lem:shift388}
Use $N,P,Q$ of Lemma~\ref{lem:pair387}. For every $0\le t\le Q-2$ the two block orders exist with branches at
\[
                         u=t+p,\qquad v=u+P
\]
except precisely when $(a,b,t)=(2,1,0)$ or $(1,2,1)$.
\end{lemma}
\begin{proof}
The case $t=0$ is Lemma~\ref{lem:pair387}. Reflection and exchange of the two branches replace $(a,b,t,p)$ by $(b,a,Q-2-t,1-p)$, since the two branches have the same sign. This settles the other endpoint, including its exception. Henceforth $1\le t\le Q-3$ and $P\ge4$.

If $t<a<t+P$, use the intervals $[0,a]$ and $[a+1,N-1]$ for the two branches with their arms. Each branch has at least one position below it for $p=1$ or above it for $p=0$. For $p=1$ traverse its upper part from the second point to the first, then descend the lower part. For $p=0$ traverse the lower part from the penultimate point to the last, then ascend the upper part. Omit empty pieces and use a singleton directly. The starting and crossing jumps have length one or two.

Reflection now reduces the remaining cases to $a\le t$. Write $A,B$ for the two arms and $m=P-a-1\ge1$. Use Lemma~\ref{lem:complete-dyadic-endpoints} throughout with the same singleton convention. We specify the paths in traversal order.

\paragraph{Negative sign.}
Here $u=t$. If $t=1$, then $a=1$. Take $A=(3)$ and start $B$ with $P,0,2$, traverse $[4,P-1]$ from four to $P-2$ if nonempty, then ascend from $v+1$ to $N-1$. When $P=4$ the join from two to six has length four.

For $t\ge2$ take $A$ consecutively on $[u+1,u+a]$. The unused middle positions form $[v-m,v-1]$. If $m\ge3$, start $B$ at $v-1$, traverse $[0,t-1]$ from $t-1$ to $t-2$, return at $v-2$, then traverse $[v-m,v-3]$ from $v-4$ to $v-3$. Finish by ascending from $v+1$ through $N-1$. The two long jumps have length $P$ and the last crossing has length four. For $m=2$ instead use $v-2$, traverse $[0,t-1]$ from $t-2$ to $t-1$, use $v-1$ and ascend from $v+1$. Finally $m=1$ forces $a=t=P-2$ and $Q=P+1$. Use $v-1$, descend from $t-1$ through zero and append $2P,2P-1$. Thus $A$ ends between the branches and $B$ above them.

\paragraph{Positive sign.}
Now $u=t+1$ and $H=[v+1,N-1]$ has size $h=Q-2-t\ge1$. If $a<t$, take $A$ descending from $u-1$ to $u-a$. For $B$ traverse $H$ from $v+2$ to $v+1$, ascend from $u+1$ to $P$, traverse $[0,t-a]$ from zero to one, then ascend from $P+1$ through $v-1$. The three joins across these pieces have length $P$. If $a=t=1$, use $A=(0)$ and the same traversal of $H$ followed by $3,1,5,4$ and the increasing interval $[6,v-1]$.

It remains to treat $a=t\ge2$. Normally take $A$ to be $u+1$ followed by the descending interval from $u-1$ through two. For $h\ge2$ traverse $H$ from $v+1$ to $v+2$, ascend from $u+2$ to $P$, use zero and one, then ascend from $P+1$ to $v-1$. Here $u+2\le P$. If $h=1$ and $t<P-2$, take $v+1$, descend from $v-1$ through $P+1$, use one and zero, then descend from $P$ through $u+2$. In both cases this gives $B$ ending in the middle and $A$ ending below $u$.

In the last case $h=1$ and $t=P-2$. For $A$ traverse $[2,u-1]$ from $u-2$ to $u-1$ and append $u+1=P$. For $B$ take $v+1$, descend from $v-1$ through $P+1$, then use one and zero. Here the terminal roles are reversed. All displayed lists fill the nonbranch positions exactly, with the prescribed lengths and dyadic jumps.
\end{proof}

\begin{theorem}[Chains in a common range]\label{thm:range388}
Fix any power of two $M\ge2$. Prepend arbitrarily many adjacent two-branch blocks to a continuation admitting shift zero. In every block choose any positive split $a+b=N-2$ with $N\ge6$ and
\[
                       M+1\le Q\le 2M .
\]
There is no restriction on the order of the blocks. The resulting core admits a common shift in $[0,2M-2]$ and its full binary completion has template complexity two if at least one block was added.
\end{theorem}
\begin{proof}
Work from the continuation outwards. Given the current shift $s$, set
\[
            d=2^{\lceil\log_2(s+2)\rceil},\qquad t=Q+s-d .
\]
Since $0\le s\le2M-2$, one has $2\le d-s\le M+1$. Indeed if $d>2$ then $s+2>d/2$ and $d\le2M$. Hence $0\le t\le Q-2\le2M-2$. Apply Lemma~\ref{lem:shift388}. The join from $t+p+P$ to $N+s+p$ has length $d$ for both signs. The four prefix signs preserve the alternation. This proves the induction, and Theorem~\ref{thm:full-core-reduction} gives the conclusion.
\end{proof}

For example take $M=4$ and independently choose in each block
\[
                   N_i=2^{e_i}+q_i,\qquad e_i\ge3,\quad q_i\in\{5,6,7\}.
\]
Then $P_i=2^{e_i}$ and $Q_i=q_i$. Every individual block fails the fixed-boundary criterion of Theorem~\ref{thm:repeat387}, yet the entire chain works with arbitrary splits, including either arm of length one. The exponents may grow or decrease without bound. More generally the recurrence works for varying ranges whenever $Q\ge d-s$ at each step. The moving root conclusion does not assert shift zero.

The programs in \texttt{anc/binary388} check the path constructions, both exceptional shifts, and the assembled signed orders. The proofs use no exhaustive search.

\subsection{Sharp ranges and a change of branch spacing}

Read blocks from the continuation outwards, starting at shift zero, and write $q=Q$ for a block's letter. Keep $N\ge6$ and the notation of Lemma~\ref{lem:shift388}. First restrict each prefix to the two branch positions $t+p,t+p+P$ with $0\le t\le q-2$, leaving the continuation intact after the prefix. Call this the prescribed spacing rule. Its exact transitions are
\[
 s\longrightarrow s+q-d,\qquad d\text{ a power of two},\qquad s+2\le d\le s+q.
\]
Indeed the join forces this equation and the lemma realizes every transition for both signs. Every letter $q\ge2$ occurs by choosing a power $P\ge\max(4,q)$ and $N=P+q$. Failure of the rule is a statement about these positions only.

\begin{theorem}[Reset criterion]\label{thm:reset389}
Fix $m=2^k$, $k\ge1$, and write $A=m$, $B=m+1$. Number the $r$ occurrences of $B$ from one. Mark index zero. In increasing order mark $j\le r$ if occurrences $j-1,j$ exist and are consecutive letters and $j-d$ is marked for some $d\in\{2,4,\ldots,2^k\}$ (powers of two only).
The word admits the prescribed spacing rule exactly when some marked $i$ satisfies
\[
 r-i\le m-2\quad\text{or}\quad
 (r-i=m-1\ \text{and the last letter is }B).
\]
\end{theorem}
\begin{proof}
All states lie in $[0,m-1]$. At $m-1$ only $B$ works and its jump $2m$ resets the state to zero. Below $m-1$ the jump $m$ always works, increasing the state by one on $B$ and leaving it unchanged on $A$. Smaller jumps $d$ add a further $m-d\ge m/2$, so at most one such jump occurs before a reset. Larger jumps are impossible below $m-1$.

From zero until the first visit to $m-1$, the state therefore counts the letters $B$ plus either zero or one correction $m-d$. The visit must be on $B$ since $A$ outputs at most $m-2$. It occurs on occurrence $d-1$, taking $d=m$ for zero correction. Conversely each such visit is possible by using $d$ on the first $B$ and $m$ elsewhere up to the visit. Thus a reset consumes exactly $d$ occurrences with the final two adjacent, which proves the marking recursion by induction. After the last reset, using $m$ throughout minimizes the state and gives precisely the stated alternatives.
\end{proof}

\begin{corollary}[Unique shortest failure]\label{cor:short389}
The shortest failing word has length $m-1+k$. It is unique. In $B^{m-1}$ insert an $A$ immediately after occurrence $2^j-1$ for each $1\le j\le k$. Consequently an interval of integers in $[2,\infty)$ works for every word under the prescribed spacing rule exactly when it is $\{2\}$ or lies in a range of Theorem~\ref{thm:range388}.
\end{corollary}
\begin{proof}
In the displayed construction no first reset is possible and the last letter is $A$. For any failure write $r=m-1+h$ with $h\ge0$, as fewer occurrences suffice for success without a reset. For every power $2\le d\le m$ with $d>h$, occurrence $d-1$ must be immediately followed by $A$. Otherwise the word ends there successfully, or a reset at $d$ leaves $r-d\le m-2$. Thus the length is at least
\[
 m-1+h+k-\#\{j:1\le j\le k,\ 2^j\le h\}.
\]
This exceeds $m-1+k$ for positive $h$, and equality at zero forces precisely the indicated insertions. Every interval crossing a range boundary contains such a pair. The singleton $\{2\}$ uses jump two throughout.
\end{proof}

\begin{theorem}[Crossing a range boundary]\label{thm:cross389}
Let $M\ge4$ be a power of two. Starting with any continuation admitting shift zero, prepend blocks in arbitrary order with $M/2<q\le2M$. Allow every positive split for $q>M$. For $q\le M$ assume either
\[
 P\ge2M,\qquad M\le a\le M+q-2,
 \qquad\text{or}\qquad
 q=P=M,\qquad M/2\le a\le M-2.
\]
Then the resulting core admits a common shift in $[0,2M-2]$. Alternatively, for letters in $[M,2M]$ all split restrictions may be dropped if the sum of preceding letters at every occurrence of $M$ is even. In either case a nonempty chain gives template complexity two for the full binary completion.
\end{theorem}
\begin{proof}
Use the least power $D\ge s+2$ whenever $D\le s+q$. Otherwise $D=2M$ since for $D\le M$ the gap $D-s$ is at most $M/2+1$. Hence
\[
 M-1\le s,\qquad M+q-1\le s+q\le2M-1,\qquad q\le M.
\]
In the first split range put $w=s+q$, $t=w-M$. The two branches at $t+p,w+p$ have spacing $M$ and join length $P$. Indeed
\[
 0\le t\le M-1,\qquad t<a<w\le N-2,
\]
where the last bound uses $s\le2M-2\le P-2$. In the second range failure forces $s=M-1$. Take $w=M-1$, $t=M/2-1$. The same inequalities hold, with spacing $M/2$ and join length $2M$.

In both cases use the separate intervals $[0,a]$ and $[a+1,N-1]$ for the two branches with their arms. To see the signs directly, on $[l,r]$ the positive branch position $x$ satisfies $l<x\le r$. Visit the positions above $x$ first, starting at $x+2$ if there are at least two, ending at $x+1$, then descend from $x-1$ to $l$. For the upper traversal take the even offsets increasingly and then the odd offsets decreasingly. Empty parts are omitted. Reflection gives the negative construction for $l\le x<r$. Thus the terminal is on the required side of its branch in each interval. The new shift $t$ stays within the induction bound.

For the parity alternative use only the prescribed spacing. Each transition adds $q$ modulo two. Failure could occur only at $q=M$, $s=M-1$, excluded by the assumed parity. The conclusion follows from Theorem~\ref{thm:full-core-reduction}.
\end{proof}

For $M=4$ the shortest failure is $BABBA$. Take $P=8$ throughout and $(a,b)=(4,6)$ on $A$, with arbitrary positive splits on $B$. The least available jumps give shifts $3,3,0,3,3$ when the two $A$ steps use the changed spacing. Thus even the shortest failure belongs to an infinite family admitting both orders. The programs in \texttt{anc/binary389} compare the reset test with direct transitions and check the changed positions.

\subsection{Four positions apart}

The split conditions in Theorem~\ref{thm:cross389} can all be removed. The point is to choose the position of the branch meeting the continuation first. The other branch can then be placed just four positions away, even when one arm has length one.

\begin{lemma}[Spacing four]\label{lem:four390}
For $0\le x$ and $x+4\le N-2$, both block orders exist with the branches at $x+p,x+4+p$, for every positive split $a+b=N-2$. Either branch can be the one meeting the continuation.
\end{lemma}
\begin{proof}
It suffices to construct the negative order. Reflecting positions by $i\mapsto N-1-i$ and exchanging the two arms gives the positive order from the negative one with lower index $N-6-x$. Translate the negative positions so the branches are at zero and four on $[-t,4+h]$, where $t=x$, $h=N-5-x\ge1$. Call the arms at zero and four $A,B$, respectively. Their lengths sum to $t+h+3$. Their terminals must be one in $[1,3]$ and one above four.

For $t<a<t+4$ split the interval after the first $a+1$ positions. In each part traverse the positions below its branch from the penultimate to the last, then ascend through the positions above it, as in Theorem~\ref{thm:cross389}. Otherwise use the following parameters. The distinguished side is the exterior interval on the side of arm $C$, of size $T$. The opposite exterior interval has size $H$.
\[
\begin{array}{c|cccc}
 & C & c=|C| & T & H\\ \hline
 a\le t&A&a&t&h\\
 a\ge t+4&B&b&h&t
\end{array}
\]
Thus $1\le c\le T$ in the first row and $1\le c<T$ in the second. Write $F$ for the other arm.

Here are full details of the finite part of the proof. On either side edge $e_j$ joins the points at distances $j,j+1$ from the exterior endpoint, measured inwards. For $T\le8$, $H\le3$, impose the following extra edges, each internal to the indicated arm. On the opposite side require $e_0$ in $F$ if $H\ge2$. On the distinguished side impose nothing if $T<6$, and otherwise require
\[
\begin{array}{c|l}
 c\le3 & e_0\text{ in }F\\
 c\ge4,\ T-c\le1 & e_0\text{ in }C\\
 c\ge4,\ T-c\ge2 & e_0\text{ in }C,\quad e_2\text{ in }F .
\end{array}
\]
All these finite cases have solutions. The lists are given in \texttt{anc/binary390/seeds.txt} with their verifier. For reproducibility the following exhaustive recursion also generates the table. For a set $S$ of available points let $L(z,S,0)$ consist of the empty list and define
\[
 L(z,S,n)=\bigcup_{\substack{y\in S\\ |y-z|\text{ dyadic}}}
 \{(y,W): W\in L(y,S\setminus\{y\},n-1)\},
\]
where $(y,W)$ prepends $y$. Take $S=[-t,4+h]\setminus\{0,4\}$. For each list $A$ in $L(0,S,a)$ test lists $B$ in $L(4,S\setminus A,b)$ until the two terminal tests and all required edges hold. The small table can be checked by reading the lists alone.

To reduce an arbitrary case, shorten $H\ge4$ to two or three of the same parity, subtracting the difference from $|F|$. For $T>8$ in the first two lines of the edge table reduce $T$ to six or seven of the same parity, keeping $c$ fixed in the first line and $T-c$ fixed in the second. In the last line reduce $c$ to four or five and $T-c$ to two or three, preserving each parity. These operations preserve the row conditions and determine the other arm length by the sum.

Restore each side independently. A marked edge $e_j$, $j=0,2$, can absorb two new exterior points by inserting them in the same orientation, with joining jumps $j+2$. While both arms need growth on one side insert the translates of both edges by four outwards, adding four points and retaining the same marked offsets. For the remaining growth of one arm by $2r$ points, start at the more exterior endpoint of its edge and visit the new points at outward distances
\[
 2,4,\ldots,2r,2r-1,2r-3,\ldots,1
\]
from the old boundary, reversing if needed. Both joins have length $j+2$. The terminals remain unchanged, proving the claim.
\end{proof}

\begin{theorem}[Unrestricted splits across ranges]\label{thm:wide390}
Let $M\ge8$ be a power of two. Starting with a continuation admitting shift zero, prepend any sequence of blocks satisfying
\[
                    N\ge M+1,\qquad 2\le Q\le2M.
\]
Every positive split is allowed. The conclusion also holds for $M=4$ with $N\ge7$ and $3\le Q\le8$. The resulting core admits a shift in $[0,2M-2]$, and for a nonempty sequence its full binary completion has template complexity two.
\end{theorem}
\begin{proof}
Given shift $s$ in the stated interval, let $D$ be the least power of two at least $s+2$. If $D\le s+Q$, apply Lemma~\ref{lem:shift388} with shift $s+Q-D$. Otherwise choose join length $d=\max(P,D)$ and put $w=N+s-d$. Since $D-s\le M+1\le N$ and $d\ge s+2$, we have $0\le w\le N-2$. Also $w\le s+Q<D\le2M$.

Place the branch meeting the continuation at $w+p$. For $N\ge9$ put the other at $z+p$, where $z=w-4$ if $w\ge4$ and $z=w+4$ otherwise. Both indices before adding $p$ belong to $[0,N-2]$. Lemma~\ref{lem:four390} applies and the join has length $d$. The new shift $z$ is at most $\max(7,2M-5)$. For $M=4$ the case $N=9$ has $Q=5$ and always uses the first rule since $D-s\le5$. For $M=4$ and $N\ge10$ one has $P\ge8$, hence $w=s+Q$. The only problematic value $w=3$ would force $s=0$, $Q=3$, contradicting $D>s+Q$.

For $N=7,8$ we need only the following small cases. For $N=7$ failure of the first rule occurs at $s=3,4$, giving $w=2,3$ respectively. For $N=8$ it occurs at $s=3$, giving $w=3$. In each case the recursion above on $[0,N-1]$ gives both orders for every split with a common $z\in[0,N-2]$ at dyadic distance from $w$. Here one loops over $z$, starts the two lists at $z+p,w+p$, and requires one terminal strictly between the branches and one above both for $p=0$ or below both for $p=1$. These witnesses are included in the same directory. The four prefix signs preserve alternation, so induction and Theorem~\ref{thm:full-core-reduction} finish the proof.
\end{proof}

In particular $M/2<Q\le2M$ alone suffices for $M\ge8$, since $Q\le P+1$ implies $P\ge M/2$. For $M=4$ the same conclusion holds with $N\ge6$ as before. For larger $M$ one can even mix $Q=2$ with $Q=2M$ when the blocks are long enough. The lower bound on $N$ matters to the argument because a short prefix may not reach the next dyadic join from a large incoming shift.

\subsection{Variable spacing and chains with decreasing block sizes}

The spacing in Lemma~\ref{lem:four390} can be chosen on the scale of the block itself. This gives a local condition on successive sizes with no global scale parameter. Throughout this subsection the first branch is the new root and the second meets the continuation.

\begin{lemma}[Every dyadic spacing from four onwards]\label{lem:all391}
Let $R\ge4$ be a power of two and $0\le x\le N-2-R$. For any positive split $a+b=N-2$, both block orders exist at positions $x+p,x+R+p$ in either assignment of the two branches.
\end{lemma}
\begin{proof}
Use Lemma~\ref{lem:four390} for four. For $R\ge8$ reflect as there, using lower index $N-2-R-x$ for the reflected negative construction. Work on $[-t,R+h]$ with branches at zero and $R$, where $t=x$ and $h=N-1-R-x\ge1$. Name the arms in increasing branch order. For $t<a<t+R$ the same separate intervals work. Otherwise use exactly the two rows of Lemma~\ref{lem:four390}, replacing $a\ge t+4$ by $a\ge t+R$ and using $a+b=t+h+R-1$. This gives the same parameters $T,H,c,C,F$ and the same exterior reductions.

For the reduced parameters first set $R=8$. Require all the marked exterior edges of that lemma and two additional properties.
\begin{enumerate}
\item Arm $F$ contains the internal edge $\{4,5\}$.
\item Every other edge of the two arm paths, including their first edges from the branches, crossing from positions at most four to positions at least five has length eight.
\end{enumerate}
The 220 lists of pairs of arms in \texttt{anc/binary391/seeds.txt} certify this finite assertion. There are $3\sum_{T=1}^8 T=108$ cases on the left and $4\sum_{T=1}^8(T-1)=112$ on the right. They can be regenerated by the preceding list recursion, rejecting disallowed crossings and requiring the indicated edge in $F$.

Translate all positions at least five by $R-8$. Replace the marked edge by the consecutive path from four to $R-3$ in its original orientation. This fills the missing positions exactly. Every other crossing now has length $R$, and the second branch moves to $R$. Only $F$ gains vertices, precisely the required $R-8$. The terminal inequalities are preserved, and no exterior mark has been lost. Restore both exterior intervals by the growth operations in Lemma~\ref{lem:four390}.
\end{proof}

Consider consecutive prefixes with the two branches at $z+p,w+p$ respectively, $0\le z,w\le N-2$, and the old root at $N+s+p$. Put
\[
 D(s)=2^{\lceil\log_2(s+2)\rceil},\qquad g(s)=D(s)-s.
\]
\begin{theorem}[Local join and control of the next join]\label{thm:local391}
For $N\ge9$ such a prefix exists for every positive split exactly when $N\ge g(s)$. In that case one can arrange
\[
                    g(z)\le \max\{9,1+\lfloor (N-1)/3\rfloor\}.
\]
\end{theorem}
\begin{proof}
The join $N+s-w$ must be dyadic in $[s+2,s+N]$. Conversely take $w=N+s-D(s)$, which lies in $[0,N-2]$. If $w<8$, use $z=w+4$ for $w<4$ and $z=w-4$ otherwise. Then $z\le7$ and $g(z)\le9$.

For $w\ge8$ let $L$ be the largest power of two at most $w$. Normally use $z=w-L$. When $z<L/2-1$ we have $D(z)\le L/2$ and $g(z)\le L/4+1$, since $D(z)/2<z+2$. When $L/2-1\le z\le L-2$ we have $g(z)\le L/2+1$ and $w+1\ge3L/2$. Finally if $w=2L-1$, use $z=w-L/2$ instead, giving $g(z)=L/2+1$. Thus in all large cases $g(z)\le1+(w+1)/3$. The spacings are powers of two at least four, so Lemma~\ref{lem:all391} applies. Use $w+1\le N-1$ and integrality to conclude.
\end{proof}

\begin{corollary}[Chains with a local size condition]\label{cor:chain391}
Starting at shift zero, prepend blocks in order $N_1,\ldots,N_k$, each at least nine, with arbitrary positive splits. It suffices that
\[
                       3N_{i+1}\ge N_i\qquad(1\le i<k).
\]
The resulting core admits both orders, and for $k\ge1$ its full binary completion has template complexity two.
\end{corollary}
\begin{proof}
The initial cost is $g(0)=2$. The integer bound in Theorem~\ref{thm:local391} is at most $N_{i+1}$ by the displayed inequality. Induct and apply Theorem~\ref{thm:full-core-reduction}.
\end{proof}

For example one may repeatedly replace $N$ by $\lfloor(N-1)/3\rfloor+1$ while this is at least nine, with arbitrary increases between decreases. In particular there is no bound on the ratio of the largest to the smallest size.

\begin{proposition}[Two limitations of consecutive prefixes]\label{prop:limits391}
The coefficient $1/3$ in the local cost bound cannot be reduced uniformly over incoming shifts, even with an additive constant. Moreover from shift zero the two successive sizes $13L-1,L$ fail in this model for every power of two $L\ge16$, whereas $13L-1,L+1$ work for every split.
\end{proposition}
\begin{proof}
First prescribe $s=2L-2$ and $N=3L/2+1$. The only possible join is $2L$, forcing $w=N-2=3L/2-1$. Hence $z=w-R$ for a power $R\le L$. For $R=L,L/2$ the values $z=L/2-1,L-1$ have cost at least $L/2+1$, with equality for the former. For $R<L/2$ the next power is $2L$ and the cost is larger. The former choice is realized by Lemma~\ref{lem:all391}. This proves sharpness for a prescribed state.

Now let $N=13L-1$ and $s=0$. Any first join $d$ and spacing $R$ satisfy $d,R\le8L$ and
\[
                       y=z+1=13L-d\pm R .
\]
The cost is one plus the distance from $y$ to the next \emph{strictly} larger power of two. If $d,R\ge L$, then $y$ is a positive multiple of $L$, giving cost at least $L+1$. Otherwise $9L/2\le y<13L$. The only possible distance less than $L$ would require $7L<y<8L$, hence $5L<d\mp R<6L$. This is impossible since the smaller power is at most $L/2$ and the larger is either at most $4L$ or exactly $8L$. Finally choose $d=8L$, $R=4L$, $z=L-1$. This gives cost $L+1$, attained for every split by the lemma, and the next join exists by Theorem~\ref{thm:local391}.
\end{proof}

These obstructions concern consecutive blocks with the stated root positions. The verifier in \texttt{anc/binary391} checks the witnesses and tests the constructions and bounds.

\subsection{Interleaving a long block with a short one}

The two-block failure in Proposition~\ref{prop:limits391} disappears if one arm may leave its block and return. The resulting shift follows a modular addition rule, allowing repeated interleaving.

\begin{lemma}[A prescribed internal edge]\label{lem:mark392}
On $[0,m-1]$ there is a dyadic traversal from zero to one containing $\{j,j+1\}$ whenever $2\le j\le m-4$.
\end{lemma}
\begin{proof}
Put $b=2\lfloor j/2\rfloor-2$. Begin with the translate by $b$ of
\[
                         0,2,3,4,5,1 .
\]
It contains the desired edge. If $b+5$ exceeds $m-1$ this would force $j>m-4$. Insert all remaining upper points between $b+4$ and $b+5$ by taking the even offsets from $b+4$ increasingly starting at two and then the odd offsets decreasingly down to three. Finally extend both ends downwards in steps of two to zero and one.
\end{proof}

\begin{theorem}[Two-block interleaving]\label{thm:return392}
Let $L\ge16$ and $d$ be powers of two. From a continuation admitting shift $s$ prepend a block of size $N$ and then a block of size $n$. Assume
\[
 6\le n\le L+4,\qquad d\ge s+2,\qquad
 L+6\le X:=N+n+s-d-8L\le3L+3 .
\]
For arbitrary positive arm splits the resulting core admits the unique shift $k$ in
\[
                 S_L=\{0,2,3,\ldots,L+1\},\qquad k\equiv X-4\pmod L
\]
selected by this rule (other orders may admit further shifts). Its full binary completion has template complexity two.
\end{theorem}
\begin{proof}
Write $a,b$ for the inner arm lengths, in root-to-continuation order. Write $X=k+4+D$. Since $L+2\le X-4\le3L-1$ and $S_L$ represents every residue once, $D=L$ or $2L$. Reserve $[0,k-1]$ for internal vertices of one inner arm. Use $[k,k+n-1]$ for the outer block, with branches at $k+p,k+4+p$ by Lemma~\ref{lem:four390}. This places the new root at $k+p$. For $k=0$ the reserved interval is empty.

The shortened inner block occupies $[k+n,N+n-1]$ with branches at $X+p,X+8L+p$. These positions are legal since $X-k-n=D+4-n\ge0$ and $N+n-X-8L=d-s\ge2$. The joins have lengths $D$ and $d$. If $k=0$, apply Lemma~\ref{lem:all391} directly to the inner block. Otherwise proceed as follows.

If $n+a\ge4L+8$, shorten the first arm by $k$ and require the edge $\{4L,4L+1\}$ on it. Otherwise shorten the second arm by $k$ and require $\{8L,8L+1\}$ on it. Both shortened lengths are positive in the respective cases, since $a\ge4L+8-n$ in the first and $b=N-2-a\ge X+8L-n-a$ in the second.

To verify the edge requirement let $c$ be the last position of the first part if the two arms with their branches occupy separate consecutive parts. In the first case $c=n+a\ge4L+8$, and in the second $c=k+n+a\le6L+3$. If $X<c<X+8L$, use the separate intervals of Lemma~\ref{lem:all391}. The required edge is strictly inside the upper portion of the first arm or the lower portion of the second, respectively. Its distance from either end of that portion is at least four. For a straight traversal it occurs automatically. For a traversal between the first two or last two positions use Lemma~\ref{lem:mark392}, reflecting and reversing as needed.

Otherwise $c\ge X+8L$ in the first case or $c\le X$ in the second. Thus the shortened arm is precisely $F$ in the proof of Lemma~\ref{lem:all391}. In negative coordinates its consecutive middle path covers offsets four through $8L-3$ from the lower branch. Reflection for the positive order gives offsets three through $8L-4$ from the lower branch. The designated edge lies in both paths.

Replace that edge $\{q,q+1\}$ by a detour through $[0,k-1]$ from zero to one, reversing when needed. Both new exterior jumps have length $q$, and the traversal exists by Lemma~\ref{lem:complete-dyadic-endpoints}. Only neutral vertices have been inserted, so the signs alternate as required. The conclusion for the completion follows from Theorem~\ref{thm:full-core-reduction}.
\end{proof}

\begin{corollary}[Repeatable descents]\label{cor:descent392}
Fix a power of two $L\ge16$. Starting at shift zero, prepend any sequence of pairs $(N_i,n_i)$, larger block first, with arbitrary positive arm splits. For each pair independently choose a power of two $d_i\ge L+3$ and require
\[
 6\le n_i\le L+4,\qquad
 9L+6\le N_i+n_i-d_i\le10L+2 .
\]
The resulting core admits the representative in $S_L$ of
\[
                      \sum_i (N_i+n_i-4)\pmod L .
\]
In particular the full binary completion has template complexity two for every nonempty sequence.
\end{corollary}
\begin{proof}
For $s\in S_L$ the hypotheses give $d_i\ge s+2$ and $L+6\le X\le3L+3$. Each $d_i$ is divisible by $L$. Thus Theorem~\ref{thm:return392} adds $N_i+n_i-4$ modulo $L$ and keeps the representative in $S_L$.
\end{proof}

Take $d_i=4L$, $N_i=13L-1$. Every $7\le n_i\le L+3$ works. In particular the obstructed pair $(13L-1,L)$ of Proposition~\ref{prop:limits391} now gives shift $L-5$ from zero. Repeating this pair gives the representative of $-5r$ after $r$ repetitions, so the first positive return to zero under this rule occurs at $r=L$. More generally $d_i$ may be arbitrarily large even for fixed $L$, permitting arbitrarily large decreases to a block of size six by taking $N_i=d_i+9L$.

There is a parity reason to track the shift. When the old continuation stays last at shift zero, all three edges between the four successive branches have even length because two minus signs cannot be adjacent. The join to the continuation also has even length if both orders put the last branch at the same offset plus $p$ within the prefix, since its offset is at most $N+n-2$. Thus the new shift must have the parity of $N+n$. In particular a single pair $(13L-1,L)$ cannot return to zero with those positions. The certificates and tests in \texttt{anc/binary392} verify the detours and the modular rule using the earlier spacing constructions.

\subsection{Arbitrary pairs above the small-block threshold}

The congruence conditions of Corollary~\ref{cor:descent392} can be dispensed with for a single pair. The conclusion here includes a common shift for the two orders. This is important for further attachments, whereas the four-arm construction in Theorem~\ref{thm:four386} does not prescribe the resulting root.

\begin{lemma}[A detour with the shortened block rooted first]\label{lem:detour393}
Suppose the continuation admits shift $s$. Let $R,d$ be powers of two with $d\ge s+2$, and let $N,n$ be the block sizes in order of prepending. Suppose
\[
 k=N+s-R-d\ge2,\qquad n\ge9,\qquad X=k+n\le R/2-8 .
\]
For arbitrary positive splits one can prepend the pair and obtain shift $X-6$.
\end{lemma}
\begin{proof}
Use $[k,X-1]$ for the outer block with branches at $X-6+p,X-2+p$ by Lemma~\ref{lem:four390}. Put the shortened inner block on $[X,N+n-1]$ with branches at $X+p,X+R+p$. Its size $R+d-s$ is at least $R+2$. The successive joins to the inner block and to the continuation have lengths two and $d$.

Write $a,b$ for the inner arm lengths. If $n+a\ge R/2+8$, shorten the first arm by $k$ and put $q=R/2$. Otherwise shorten the second by $k$ and put $q=R$. In the first case $a-k\ge R/2+8-X\ge16$. In the second case $b-k\ge R-a>0$.

We check that the selected arm can contain $\{q,q+1\}$, as in Theorem~\ref{thm:return392}. Write $c$ for the end of the first part in the separate-interval construction. In the first case $c=n+a\ge R/2+8$. In the second case
\[
 c=k+n+a\le k+R/2+7\le R-n-1 .
\]
For $X<c<X+R$ the designated edge is therefore inside the upper portion of the first arm or the lower portion of the second, respectively. Indeed $R/2-X\ge8$ and $X\ge11$, leaving at least four positions of clearance at both ends even after the sign shift. Use Lemma~\ref{lem:mark392} for a folded traversal and the consecutive order for a straight one. Outside this case only the first choice with $c\ge X+R$ can occur, since $c>X$ by positivity. The selected arm is then the arm $F$ of Lemma~\ref{lem:all391}, whose middle path contains the required edge for either sign.

Insert $[0,k-1]$ between $q$ and $q+1$ by a traversal from zero to one, reversing as necessary. The two jumps of length $q$ are dyadic, and all inserted vertices are neutral. The two block orders thus give the asserted shift.
\end{proof}

\begin{theorem}[Arbitrary pairs with a common output shift]\label{thm:pairs393}
Let $N,n\ge9$. From a continuation admitting shift zero, prepend a block of size $N$ and then one of size $n$, with arbitrary positive arm splits. The resulting core admits a common shift and its full binary completion has template complexity two.

More generally an incoming shift $s$ suffices if $g(s)\le N$ and either $N\le3n$ or $s\le n$. In the latter case with $N>3n$ the output shift is at most
\[
             \max\{n-2,R/2-14\},\qquad
             R=2^{\lfloor\log_2(N+s)\rfloor}.
\]
\end{theorem}
\begin{proof}
If $N\le3n$, Theorem~\ref{thm:local391} works twice. Otherwise $s\le n$ and $N>3n$. Put $E=N+s-R$. We have $R>(N+s)/2>3n/2$, so $R\ge s+2$ and $0\le E\le N-2$. A join of length $R$ places the second inner branch at $E+p$. We first seek a first branch at $z+p$ such that $g(z)\le n$. Whenever this works, Lemma~\ref{lem:all391} supplies the inner block at the specified spacing and Theorem~\ref{thm:local391} supplies the outer block, with output at most $n-2$.

If $E<4$, take $z=E+4\le7$. Otherwise let $d$ be the largest power of two at most $E$ and put $k=E-d$, so $d\le R/2$. Try $z=k$, of spacing $d$. If this fails and $k=d-1$, take $z=E-4=2d-5$ instead, with $g(z)=5$.

It remains that $k\le d-2$ and $g(k)>n$. Since $d$ is an available power at least as large as $k+2$, we have
\[
                       d-k>n,\qquad k+n\le d-1 .
\]
Also $k\ge2$ since $g(0)=2$ and $g(1)=3$, so $d\ge s+2$. If $k+n\le R/2-8$, interchange the roles of the two powers, using $d$ for the join and $R$ for the spacing. Lemma~\ref{lem:detour393} gives shift $k+n-6\le R/2-14$.

In the remaining case $d=R/2$, since $d>n\ge9$ and $d\le R/4$ would imply $d-1\le R/2-8$. Write $\delta=d-k$, so $E=R-\delta$ and $n+1\le\delta\le n+7$. Return to the join of length $R$, but reverse the assignment of the two branches. Choose $B=4$ if $\delta\le n+4$ and $B=8$ otherwise. Then
\[
                 z=E+B=R-(\delta-B),\qquad 2\le\delta-B\le n .
\]
Here $z\le N-2$ because $N-z=R-s-B\ge 2(n+1)-n-8\ge 2$. The power $R$ gives $g(z)\le\delta-B\le n$. This completes the construction. Shift zero satisfies the hypotheses, and Theorem~\ref{thm:full-core-reduction} gives the conclusion.
\end{proof}

\begin{corollary}[A further block after an arbitrary descent]\label{cor:third393}
Starting at shift zero take $N>3n$ with $n\ge9$, and put $R=2^{\lfloor\log_2 N\rfloor}$. A third block of any size
\[
                m\ge\max\{9,\lceil n/3\rceil,R/4+1\}
\]
can be prepended after this pair, with all three splits arbitrary.
\end{corollary}
\begin{proof}
On the consecutive route choose the outer order by Theorem~\ref{thm:local391}, giving next cost at most $\max\{9,\lceil n/3\rceil\}$. On the detour route the shift is at most $R/2-14$, so its next power is at most $R/2$ and its cost at most $R/4+1$. Apply that theorem once more.
\end{proof}

For example $N=207$, $n=16$ give $R=128$, $E=79$, $d=64$, $k=15$. The detour gives shift $25$, with next cost seven. The general bound on a third size need not be tight. The programs in \texttt{anc/binary393} test the cases of the proof and reconstruct signed orders. The theorem does not assert that every output shift satisfies the hypotheses for an arbitrary next pair.

\subsection{Sharing a detour between two arms}

The restriction on the third size in Corollary~\ref{cor:third393} can be removed. We first allow the two arms of one block to share a reserved interval. This also removes the upper bound on the incoming shift in the steep descent case of Theorem~\ref{thm:pairs393}.

\begin{lemma}[Shared detour]\label{lem:share394}
Suppose a continuation admits shift $s$. Prepend a block of size $N$ with arbitrary positive arms $a,b$. Let $d,R$ be powers of two with $d\ge s+2$, and put
\[
                  k=N+s-d-R\ge15 .
\]
Let a further sequence of blocks of total size $S\ge9$ satisfy $X=k+S\le R-1$. Suppose that, on a continuation admitting shift zero, this sequence can be placed as a prefix of length $S$ with output shift $t$, leaving that continuation intact. Then the whole construction admits shift $k+t$, leaving the original continuation intact.
\end{lemma}
\begin{proof}
As throughout, $p=0,1$ specifies the sign. Reserve $[0,k-1]$ for internal arm vertices. Place the further sequence on $[k,X-1]$, with its continuation starting at $X$. On $[X,N+S-1]$ put the shortened block with branches at $X+p,X+R+p$. Its size is $R+d-s\ge R+2$, and the join to the original continuation at $N+S+s+p$ has length $d$. We must restore $k$ vertices without changing the nonzero signs.

Give the first arm $j$ positions $[0,j-1]$ and the second the remaining $k-j$ positions $[j,k-1]$. Set $C=X+a$. The end of the first part in the separate-interval construction is $c=C-j$. Choose
\[
 j=\begin{cases}
 0 & C\le R+k-5,\\
 k & C\ge R+k+6,\\
 \max(5,C-R-k+5)&\text{otherwise}.
 \end{cases}
\]
In the intermediate case $5\le j\le10$, $k-j\ge5$ and $R+6\le c\le R+k-5$. Indeed $C\ge R+k-4$ and $k\ge15$. Thus whenever $j>0$ we have $c\ge R+6$, and whenever $j<k$ we have $c\le R+k-5$. These bounds ensure positivity of both shortened arms. For the first use $a-j=c-X$ and for the second use $b-k+j=N+S-2-c\ge X+R-c$ when it is shortened.

If $j>0$ require the first arm to contain $\{R+3,R+4\}$. If $j<k$ require the second to contain $\{R+k-2,R+k-1\}$. When $X<c<X+R$, use the separate intervals in Lemma~\ref{lem:all391}. The first required edge is inside $[X+p+1,c]$ with at least two points on either side, since $X\le R-1$ and $c\ge R+6$. The second is inside $[c+1,X+R+p-1]$ with at least two points on either side, since $c\le R+k-5$ and $S\ge9$. Use consecutive traversals or Lemma~\ref{lem:mark392} with reflection and reversal for folded traversals. Otherwise $c\ge X+R$, forcing $j=k$. The first arm is then $F$ in Lemma~\ref{lem:all391}. Its consecutive middle path contains the required edge, since the lower endpoint has offset $R+3-X$ from $X$ and $24\le X\le R-1$.

Replace the first marked edge, when required, by a traversal of $[0,j-1]$ from three to four. Replace the second, when required, by a traversal of $[j,k-1]$ from $k-2$ to $k-1$. Reverse each traversal if necessary. Each nonempty interval has size at least five, so Lemma~\ref{lem:complete-dyadic-endpoints} applies. Both jumps at each replacement have length $R$. All new positions are neutral and the outer root is at $k+t+p$.
\end{proof}

\begin{theorem}[Two blocks from any feasible incoming shift]\label{thm:incoming394}
Let $N,n\ge9$. If $g(s)\le N$, then from shift $s$ any two blocks of sizes $N,n$ in order of prepending admit a common output shift, for arbitrary positive splits.
\end{theorem}
\begin{proof}
Set $d=D(s)$ and $w=N+s-d\in[0,N-2]$. With the second branch at $w+p$, seek a first branch at $z+p$ with $g(z)\le n$. For $w<8$ choose $z=w+4$ if $w<4$ and $z=w-4$ otherwise. For $w\ge8$ take the largest power $R\le w$ and put $k=w-R$. If $k=R-1$, take $z=w-4=2R-5$, with cost five. Otherwise try $z=k$. In every successful case use Lemma~\ref{lem:all391} followed by Theorem~\ref{thm:local391}.

If this fails, $g(k)>n\ge9$, whence $k\ge15$ because $g(u)\le9$ for $0\le u\le14$. Also $k\le R-2$, so $k+n<D(k)\le R$. Apply Lemma~\ref{lem:share394} with $S=n$, using Theorem~\ref{thm:local391} for the single outer block from zero.
\end{proof}

\begin{theorem}[Arbitrary triples above the small-block threshold]\label{thm:triple394}
Starting at shift zero, prepend three blocks of any sizes $N,n,m\ge9$, in that order, with arbitrary positive arm splits. The resulting core admits a common shift and its full binary completion has template complexity two. More generally the same holds from shift $s$ if $g(s)\le N$ and either $N\le3n$ or $s\le n$.
\end{theorem}
\begin{proof}
If the first block can be placed with output $z$ of cost at most $n$, apply Theorem~\ref{thm:incoming394} to the remaining two blocks. This covers $N\le3n$ by Theorem~\ref{thm:local391}.

Suppose now $N>3n$ and $s\le n$. Use the first choices in Theorem~\ref{thm:pairs393}, with $R$ the largest power at most $N+s$ and $E=N+s-R$. For $E<4$ the choice $z=E+4$ works. Otherwise let $d$ be the largest power at most $E$, and put $k=E-d$. The choices $z=k$ and, for $k=d-1$, $z=E-4$ leave only
\[
          k\le d-2,\qquad g(k)>n,\qquad k\ge15,\qquad
          k+n<D(k)\le d\le R/2 .
\]
In particular $d\ge s+2$. Use $d$ as join length and $R$ as spacing.

If $m<g(k)$, then $k+n+m<2d\le R$. Apply Lemma~\ref{lem:share394} around both remaining blocks, taking $S=n+m$ and using Theorem~\ref{thm:pairs393} from zero inside the reserved construction.

If $m\ge g(k)$, apply the lemma around just the block of size $n$. From zero this block has an output shift $0\le t\le n-2$ by Theorem~\ref{thm:local391}. Since $k+t+2\le k+n<D(k)$, the same power remains available, giving
\[
                         g(k+t)\le D(k)-k-t\le m .
\]
The last block can now be joined by Theorem~\ref{thm:local391}. In both cases the continuation stays intact, and Theorem~\ref{thm:full-core-reduction} gives the conclusion.
\end{proof}

For example the sizes $207,16,9$ give $R=128$, $d=64$, $k=15$ and $g(k)=17$. The two outer blocks fit together in the shared construction. With the inner first arm of length $120$ one has $X=40$, $C=160$, so the first arm alone supplies the reserved vertices. With length $103$ instead, $C=143$ and the two arms supply five and ten vertices. The checks in \texttt{anc/binary394} reconstruct both orders, including the cases when the two detours are used together. The output shift need not be zero, so the triple theorem does not by itself give unrestricted chains.

\subsection{Extending the shared detour and iterating it}

The bound $X\le R-1$ in Lemma~\ref{lem:share394} leaves a short gap in the induction. To close it, we can replace the first edge out of a branch, including the case in which its arm has just one vertex after shortening.

\begin{lemma}[Six additional positions]\label{lem:extra395}
Lemma~\ref{lem:share394} also holds when $R\ge32$ and $X=k+S=R+e$ with $0\le e\le5$.
\end{lemma}
\begin{proof}
Keep the intervals and the two branch positions of that lemma. Let $j$ be the number of reserved vertices assigned to the first arm. Put
\[
 j=\begin{cases}
 0 & a\le k-e-3,\\
 \min(a-1,k-2)& k-e-2\le a\le k,\\
 k & a\ge k+1 .
 \end{cases}
\]
Write $u=a-j$, so the end of the first part in the separate-interval construction is $c=X+u$. In the first two rows $1\le u<R$ and $b-(k-j)\ge R-u>0$, using $N\ge R+k+2$ and $k<X$. In the last row only the first arm is shortened and $u\ge1$.

For $u<R$ use separate intervals, with the consecutive or folded traversals in Lemma~\ref{lem:four390}. To insert $[0,j-1]$ when $j>0$, take the first edge on the first arm and subtract $R$ from both endpoints. For $p=0$ the translated endpoints are $e,e+1$. For $p=1$ they are $e+1$ followed by $e$, $e+2$ or $e+3$ according as $u=1$, $u=2$ or $u\ge3$. All lie in the reserved interval. Indeed in the middle row $u=1$ gives $j\ge k-e-3\ge e+2$, while $u=2$ gives $j=k-2$. In the last row $j=k\ge15$. In every nonempty case $j\ge7$. Use Lemma~\ref{lem:complete-dyadic-endpoints} between the translated endpoints and replace the original edge by this detour.

For $u\ge R$ only the last row occurs. Use Lemma~\ref{lem:all391} as in the proof of Lemma~\ref{lem:share394}. The first arm is $F$ and contains $\{X+4,X+5\}$ for either sign. Translate these endpoints by $-R$ to insert $[0,k-1]$.

It remains to insert $[j,k-1]$ if $j<k$. In the first row take the edge $\{c+1,c+2\}$ on the second arm. In the folded lower traversal the two lowest points are consecutive along the path, since the two parity lists meet there. In the straight traversal the same edge occurs. The translated endpoints $e+a+1,e+a+2$ belong to $[0,k-1]$. In the middle row use $\{R+k-2,R+k-1\}$. It lies in $[c+1,X+R+p-1]$ with at least two positions on either side since $u\le2$, $e\le5$, $k\ge15$ and $S\ge9$. Use Lemma~\ref{lem:mark392} if needed. The translated endpoints are the last two points of $[j,k-1]$, so even a two-point interval works. All replacements have exterior jumps $R$ and preserve the terminals, proving the assertion.
\end{proof}

\begin{theorem}[Triples from any feasible shift]\label{thm:anythree395}
For $N,n,m\ge9$ the conclusion of Theorem~\ref{thm:triple394} holds whenever $g(s)\le N$.
\end{theorem}
\begin{proof}
Use the first placement in Theorem~\ref{thm:incoming394} with $d=D(s)$, $w=N+s-d$. If it gives $g(z)\le n$, use that theorem for the two remaining blocks. Otherwise, with $R$ the largest power at most $w$, we have
\[
 k=w-R\ge15,\quad k\le R-2,\quad n<h:=g(k),\quad k+h=D(k)\le R .
\]
If $n+m<h+6$, then $k+n+m\le R+5$. Enclose both blocks by Lemmas~\ref{lem:share394} and~\ref{lem:extra395}, using Theorem~\ref{thm:pairs393} at shift zero. Here $R\ge32$ since $k\ge15$ and $k\le R-2$.

Otherwise enclose just the block of size $n$ by Lemma~\ref{lem:share394}. From zero use positions $n-6+p,n-2+p$ by Lemma~\ref{lem:four390}. Its join has length two. For the resulting shift $v=k+n-6$ we have $v+2\le D(k)$ and
\[
                          g(v)\le D(k)-v=h-n+6\le m .
\]
Apply Theorem~\ref{thm:local391} to the final block.
\end{proof}

\begin{theorem}[Four arbitrary blocks]\label{thm:four395}
Prepend four blocks of sizes $N,n,m,l\ge9$ in that order, with arbitrary positive splits, to a continuation admitting shift zero. The resulting core admits a common shift and its full binary completion has template complexity two. More generally this holds if $g(s)\le N$ and either $N\le3n$ or $s\le n$.
\end{theorem}
\begin{proof}
If the first block gives a shift of cost at most $n$, use Theorem~\ref{thm:anythree395}. Otherwise follow the initial choices of Theorem~\ref{thm:triple394}. With its notation we have
\[
 k\ge15,\quad n<h=g(k),\quad D(k)\le d\le R/2,\quad
 k=N+s-R-d,\quad d\ge s+2 .
\]
The key estimate is
\[
                 k+3(h-1)=3D(k)-2k-3\le 2D(k)-1\le R-1,
\]
since $k+2>D(k)/2$. Thus the shared detour can enclose up to three successive blocks of sizes less than $h$.

Take the longest initial run of $n,m,l$ with each size less than $h$. Enclose that run using Lemma~\ref{lem:share394}. If it has length three, Theorem~\ref{thm:triple394} from zero finishes the construction. For a shorter run we arrange that its output $t$ from zero satisfies $t\le h-2$. This is immediate for one block. For two blocks, if $n\le3m$, use Theorem~\ref{thm:local391} twice to obtain $t\le m-2$. If $n>3m$, Theorem~\ref{thm:pairs393} bounds $t$ by $\max\{m-2,2^{\lfloor\log_2 n\rfloor}/2-14\}\le h-2$.

Consequently $k+t+2\le D(k)$ and $g(k+t)\le h$. The next size is at least $h$, so Theorem~\ref{thm:local391} or Theorem~\ref{thm:incoming394} handles the remaining one or two blocks. Theorem~\ref{thm:full-core-reduction} gives the assertion about the completion.
\end{proof}

\begin{proposition}[Recursive sufficient test for longer chains]\label{prop:rec395}
For a finite list $A$ of block sizes at least nine and an incoming shift $s$, define a set $P(A,s)$ as follows. Set $P(\varnothing,s)=\{s\}$. For $A=(N,B)$, where $B$ denotes the remaining list, start with the empty set and perform the following unions for powers of two $d,R$ with $s+2\le d\le N+s$ and $4\le R\le N-2$. Write $w=N+s-d$.
\begin{enumerate}
\item For $z=w\pm R$ in $[0,N-2]$ include $P(B,z)$.
\item For $k=w-R\ge15$ split $B$ into a nonempty initial run $C$ of total size $S$ and a remainder $E$, allowing $E$ empty. If $k+S\le R-1$, or $R\ge32$ and $k+S\le R+5$, include $P(E,k+t)$ for each $t\in P(C,0)$.
\end{enumerate}
Every member is a common output shift for every positive split. A nonempty output set for a nonempty list implies template complexity two for the full binary completion.
\end{proposition}
\begin{proof}
Induct on list length with the additional requirement that the old continuation remains intact. The first union uses Lemma~\ref{lem:all391}. For the second, apply the induction hypothesis to $C$, use Lemma~\ref{lem:share394} or Lemma~\ref{lem:extra395}, and apply the induction hypothesis to $E$. Both lists are shorter than $A$. The signs are preserved in each operation, and Theorem~\ref{thm:full-core-reduction} applies.
\end{proof}

For example with $s=62$ and sizes $49,9,9$, the choice $d=64$, $R=32$ gives $k=15$ and $X=33$. This illustrates the extended detour. The checks in \texttt{anc/binary395} reconstruct both signed prefixes. The recursive test makes no necessity claim.

\subsection{Several gaps and arbitrarily long runs of size nine}

Write $9^r$ for a list of $r$ blocks of size nine. We determine an exact limitation of Proposition~\ref{prop:rec395} and remove it by allowing several disjoint intervals of neutral vertices.

\begin{proposition}[An exact cutoff for the recursive test]\label{prop:cut396}
For every power of two $L\ge16$,
\[
 P((13L-1,9^r),0)\ne\varnothing
 \quad\Longleftrightarrow\quad
 9r\le7L+6 .
\]
\end{proposition}
\begin{proof}
For $r=0$ use Theorem~\ref{thm:local391}. For positive $r$ satisfying the bound take $d=4L$, $R=8L$, $k=L-1$ in the second union. The whole run fits since $k+9r\le R+5$. From zero any run of nines can be placed by the first union alone, since the output lies in $[0,7]$ and every such shift has cost at most nine.

Conversely Proposition~\ref{prop:limits391} gives $g(z)\ge L+1$ for every legal first placement, including $z=k$ for the second union. A run of nines from zero in this test can only return $0\le t\le7$, since no size-nine block admits the second union. Thus $g(k+t)\ge g(k)-t\ge L-6>9$, by monotonicity of $D$. No remaining nine can be processed, so the entire run must be enclosed. As $d,R\le8L$ and $d+R<13L-1$, one has $d+R\le12L$. Hence $k\ge L-1$ and $9r\le R+5-k\le7L+6$.
\end{proof}

\begin{lemma}[Several reserved intervals]\label{lem:gaps396}
Use the hypotheses on $N,s,d,R,k$ in Lemma~\ref{lem:share394}. Put $X=k+S\le R-2$ with $S\ge9$. In $[0,X-1]$ reserve disjoint intervals of total size $k$, each of length at least nine. Suppose the other $S$ positions support the outer blocks for both signs, with the required alternating signs, a common output shift, and a dyadic join to $X+p$. Then the reserved intervals can be filled with internal vertices of the two inner arms, preserving the output shift for every positive split $a+b=N-2$.
\end{lemma}
\begin{proof}
As before use branches $X+p,X+R+p$. Translate each reserved interval by $R$, obtaining intervals $[l,r]$ in $[R,X+R-1]$. Assign an initial portion of their union in increasing order to the first arm and the rest to the second. If $j$ points are assigned to the first arm the proposed cut is $c=X+a-j$.

Here is the assignment rule. Begin at $c=X+a$ and scan the translated intervals from left to right. For an interval of length $b'=r-l+1$, if $c\le r-3$, give it and all later intervals to the second arm and stop. If $c\ge l+3+b'$, give it to the first arm, reduce $c$ by $b'$ and continue. Otherwise give its first $i=\max(3,c-r+3)$ points to the first arm and the rest to the second, reduce $c$ by $i$ and stop, giving all later intervals to the second arm. In this last case $r-2\le c\le l+b'+2$ before reduction, hence $3\le i\le b'-3$ and $l+3\le c-i\le r-3$.

Thus each piece has at least three points. For each first-arm piece starting at $l$ the final cut satisfies $c\ge l+3$, and for each second-arm piece ending at $r$ it satisfies $c\le r-3$. Earlier first-arm inequalities persist because each further reduction leaves the cut at least three above the new left endpoint. In particular $c>X$, and if the second arm is shortened then $c<X+R$, so both shortened arms have positive length.

For $c<X+R$ use separate intervals as in Lemma~\ref{lem:four390}. The first three points of every first-arm piece lie in $[X+p+1,c]$, and the last three of every second-arm piece lie in $[c+1,X+R+p-1]$. On a straight traversal take an adjacent edge within each such triple. On a folded traversal take its two extreme points, since the two parity lists use every edge of difference two in that part. For $c\ge X+R$ all intervals belong to the first arm. Its consecutive middle path from Lemma~\ref{lem:all391} contains $[X+4,X+R-4]$ for either sign. Each translated interval loses at most three points at either end upon intersection with this range, so still contains an adjacent edge there.

For each selected edge subtract $R$ from its endpoints and traverse the corresponding original piece between those endpoints. The selected pair includes an extreme of the piece in the separate-interval case (choose the outermost adjacent edge for a straight traversal). In the middle-path case the piece has at least nine points. Thus Lemma~\ref{lem:complete-dyadic-endpoints} applies in every case. Replacing the disjoint edges by these traversals gives two jumps of length $R$ per piece. Only neutral vertices have been restored.
\end{proof}

\begin{theorem}[An arbitrary initial block and a run of nines]\label{thm:nines396}
Let $0\le s\le7$. From a continuation admitting shift $s$ prepend any block of size $N\ge9$, then any number $r\ge0$ of size-nine blocks. All positive splits are allowed. The resulting core admits a common shift and its full binary completion has template complexity two. If $r\ge1+\lfloor N/11\rfloor$, the output shift can be taken in $[0,7]$.
\end{theorem}
\begin{proof}
For $r=0$ apply Theorem~\ref{thm:local391}. A shift of cost at most nine permits one nine by that theorem and thereafter any number, always with output at most seven.

First try a consecutive placement with such a cost. For $9\le N<128$ the following finite test succeeds for all $119\cdot8$ inputs. Loop over powers $d$ in $[s+2,N+s]$, powers $R$ in $[4,N-2]$ and both signs in $z=N+s-d\pm R$. Accept if $0\le z\le N-2$ and $g(z)\le9$. The verifier in \texttt{anc/binary396} checks the stated count. Lemma~\ref{lem:all391} gives the orders.

For $N\ge128$ let $R$ be the largest power of two at most $N+s$ and write $E=N+s-R$. Use join $R$ with second branch at $E+p$. For $E<4$ choose first shift $E+4$. Otherwise let $d$ be the largest power at most $E$ and try $k=E-d$. If $k=d-1$ one can instead use $E-4$ of cost five. We are left with $g(k)>9$, $15\le k\le d-2$ and $d\le R/2$. In particular $d\ge s+2$. Interchange the roles of the two powers, using join $d$ and spacing $R$.

For $15\le k\le30$ the cost condition forces $15\le k\le22$. Put $b'=k-11$, $X=k+9$. Reserve $[0,b'-1]$ and use the nine positions starting at $b'$ with branches at $b'+p,b'+4+p$. Place the shortened inner block starting at $b'+9$ with branches at $X+p,X+R+p$. The joining difference is sixteen. If $9+a\ge R/2+8$ shorten the first arm by $b'$ and use the edge starting at $q=R/2$. Otherwise shorten the second and use $q=R$. Indeed the separate cut in the first case is $9+a\ge R/2+8$, and in the second it is $b'+9+a\le R/2+18$. Since $X\le31$ and $R\ge128$, the chosen arm remains positive and the edge is available by the separate and middle-path constructions of Theorem~\ref{thm:return392}. Insert the reserved interval from zero to one across this edge. The output $b'\in[4,11]$ has cost at most nine.

Finally suppose $k\ge31$. The intervals $[9,14]$ and $[23,30]$ together represent every residue modulo eleven. Choose $t$ in their union congruent to $k$, and put
\[
                 f=\min\{r,(k-t)/11\},\qquad b'=k-11f .
\]
Here $f\ge1$, $b'\ge9$, and $X=k+9f\le20k/11\le R-2$ since $k<R/2$. Reserve the first $b'$ positions, followed by $f$ repetitions of nine occupied positions and eleven reserved positions. Each occupied interval starting at $u$ uses branches $u+p,u+4+p$. Successive intervals start twenty apart, and the last is followed by the shortened inner block at $X$, so every joining difference is sixteen. Apply Lemma~\ref{lem:gaps396}. The output is $b'$. If any nines remain, $b'=t$ has cost at most nine, as required. The stated run length ensures at least one further nine in this last case and also suffices in the earlier cases. Apply Theorem~\ref{thm:full-core-reduction}.
\end{proof}

\begin{corollary}[Repeated arbitrary decreases]\label{cor:repeat396}
From shift zero concatenate arbitrarily many lists $(N_i,9^{r_i})$ with independent $N_i\ge9$ and arbitrary splits. It suffices that $r_i\ge1+\lfloor N_i/11\rfloor$ except on the final list, where any $r_i\ge0$ is allowed.
\end{corollary}
\begin{proof}
Apply Theorem~\ref{thm:nines396} successively. Each nonfinal list returns a shift in $[0,7]$.
\end{proof}

Thus $(207,9^{14})$ already separates the two methods. The cutoff applies only to the specified recursion.

\subsection{Independently varying blocks after an arbitrary first block}

The run of nines can be replaced by an arbitrary word on forty sizes. The key is to spend a variable number of the reserved positions at each join. We give a bound on how soon the construction can be restarted.

\begin{lemma}[A transition on the remaining positions]\label{lem:spend397}
Let $K\ge15$, $9\le n\le48$ and $g(K)>n$. Exclude for now the pairs
\[
                         15\le K\le17,\qquad 9\le n\le26-K .
\]
Choose nonnegative $b,t$ with $b+t=K$, each zero or at least nine, and branch offsets $z,w\in[0,n-2]$ such that $|z-w|$ is a power of two at least four and $n+b-w$ is dyadic. Such choices exist with either
\[
 \begin{array}{ll}
 \text{(i)} & g(t+z)\le9,\\
 \text{(ii)} & z=0,\quad b\ge n,\quad t\ge31 .
 \end{array}
\]
For $K<192$ at most two steps suffice to terminate, where (i) terminates and (ii) repeats with $K$ replaced by $t$ and an independently chosen next size. A state with $g(K)\le n$ needs no such step. For $K\ge192$ one can use (ii) with $t\le(K+75)/2$.
\end{lemma}
\begin{proof}
For the large case take the largest power $D\le K+n-35$ and set
\[
                 z=0,\qquad w=4,\qquad b=D+4-n .
\]
Here $D\ge128$, so $b\ge n$, and $31\le t=K+n-4-D<(K+n+27)/2$.

For clarity we specify the complete finite check in \texttt{anc/binary397}. In increasing order $K=15,\ldots,191$, compute an integer $H(K)$ by maximizing over $9\le n\le48$, omitting the excluded pairs. For $g(K)\le n$ enter zero. Otherwise enter the minimum of one for each choice (i) and $1+H(t)$ for each choice (ii). Enumerate $w=0,\ldots,n-2$, $D=2,4,\ldots,128$ (powers only), $b=D+w-n$, $t=K-b$, and $z=w\pm B$ with $B=4,8,16,32$, retaining precisely the stated conditions. Larger powers are unnecessary since $n+K<256$. The minimum is always over a nonempty set, and (ii) refers only to earlier indices at least 31. The result is $H(K)=2$ on $[86,105]\cup[150,191]$, and $H(K)\le1$ elsewhere.
\end{proof}

\begin{theorem}[A large block followed by a variable sequence]\label{thm:variable397}
From any shift $s\in U=[0,14]\cup\{27\}$ prepend a block of arbitrary size $N\ge9$ followed by any finite sequence of blocks of sizes in $[9,48]$. Every split into positive arms is allowed independently. The resulting core admits a common shift and its full binary completion has template complexity two.

Define $J(N)$ to be the least nonnegative integer $j$ for which
\[
                   75+\frac{(N+27)/2-75}{2^j}<192 .
\]
After at least $J(N)+3$ following blocks the output shift can be taken in $U$.
\end{theorem}
\begin{proof}
First observe that any shift $v$ with $g(v)\le9$ accepts every size $n\in[9,48]$ and returns a shift in $U$. Indeed put the second branch at $w+p$, $w=n-g(v)\in[0,46]$. For $w<4$ take $z=w+4$. Otherwise subtract the largest power at most $w$ to obtain $z$, except at $w=31$ where this would give 15. In that case subtract four instead to obtain $z=27$. Lemma~\ref{lem:all391} applies, and every element of $U$ has cost at most nine.

For $9\le N<128$ the finite test in Theorem~\ref{thm:nines396}, now with $s\in U$, succeeds for all $119\cdot16$ inputs, giving cost at most nine. For $N\ge128$ repeat the first choices of that theorem, writing $R$ for the largest power at most $N+s$ and $E=N+s-R$. The join of length $R$ is legal. If $E<4$ use shift $E+4$. Otherwise take the largest power $d\le E$ and try $k=E-d$, using $E-4$ if $k=d-1$. Thus we need only consider
\[
             g(k)>9,\qquad 15\le k\le d-2,\qquad d\le R/2 .
\]
In particular $d\ge32\ge s+2$. With no further block we may simply use shift $k$. Otherwise interchange the two powers as in Theorem~\ref{thm:nines396}.

We describe the placement in coordinates with zero at the first branch of the shortened inner block before adding $p$. Leave $k$ positions to distribute as neutral vertices of its arms, and start with $K=k$. At each unfinished stage the current root has offset zero in its own block. For an incoming size $n$ with $g(K)>n$ apply Lemma~\ref{lem:spend397}, subject to the exception treated below. Immediately to the left of the current block place $b$ reserved positions and then the new block of length $n$ farther left. Its offsets $z+p,w+p$ give join $n+b-w$. In case (ii) continue with $K=t$. In case (i) put the remaining $t$ reserved positions at the far left and finish with shift $t+z$ of cost at most nine.

If the list ends at an unfinished stage, put all $K$ remaining positions at the far left. Do the same if $g(K)\le n$, in which case the next block and all subsequent blocks can now be handled by the initial observation. Translate the whole placement to start at zero. Every nonempty reserved interval has length at least nine. To check the space bound let $S$ be the sum of sizes placed during the transitions. The steps of type (ii) use at least as many reserved positions as occupied ones, so before a final step $S\le k-K$. A final step (i) adds at most $K+1$ since $n<g(K)\le K+2$. Thus
\[
                     X=k+S\le2k+1\le R-3 .
\]
When $S>0$ Lemma~\ref{lem:gaps396} fills all gaps. When $S=0$ the original consecutive placement with shift $k$ suffices.

The excluded pairs can arise only at the first transition. For these $15\le k\le17$ and $9\le n\le26-k$. Put $b'=k+n-20\in[4,6]$ and reserve $[0,b'-1]$. Use the outer block at $b'$ with offsets $p,4+p$, and the inner block starting at $b'+n$ with branches at $X+p,X+R+p$ where $X=k+n$. The join is sixteen. Shorten the first arm by $b'$ if $n+a\ge R/2+8$, otherwise shorten the second. The respective cuts are $n+a\ge R/2+8$ and $b'+n+a\le R/2+13$. Since $R\ge128$ and $X\le26$, the marked edges at $R/2$ and $R$, respectively, are available exactly as in the proof of Theorem~\ref{thm:nines396}. The detour from zero to one gives output $b'\in U$.

Finally $k\le(N+27)/2$. Each large step halves the excess over 75 or does better. Hence at most $J(N)$ large steps and two finite steps are needed before the cost is at most nine or the next block can be joined by the initial observation. One further block suffices to reach $U$. Theorem~\ref{thm:full-core-reduction} proves the assertion about the completion.
\end{proof}

\begin{corollary}[Logarithmic separation]\label{cor:log397}
From shift zero prepend any finite concatenation of lists, each consisting of an arbitrary size $N_i\ge9$ followed by independently chosen sizes in $[9,48]$. It suffices to take at least $J(N_i)+3$ such following blocks in each nonfinal list. The final list may have none. All positive arm splits work.
\end{corollary}
\begin{proof}
Theorem~\ref{thm:variable397} returns a shift in $U$ at each required restart.
\end{proof}

For example after size $1024$ any six sizes in $[9,48]$ suffice before another arbitrary block. The spacing requirement is sufficient only. Unrestricted successive large sizes with no intervening blocks remain outside this argument.

\subsection{Arbitrary chains of blocks of size at least nine}

We remove both the upper bound on subsequent sizes and the separation requirement. The quantity that controls the construction is the cost of the next join. Whenever a block of size $n$ cannot be joined directly, we either bring the cost down to nine or reduce it by at least $n$. This pays for the space occupied by the new block in the construction of Lemma~\ref{lem:gaps396}.

\begin{lemma}[Intervals of length seven]\label{lem:seven398}
Lemma~\ref{lem:gaps396} still holds for $R\ge32$, $X\le R-1$ and reserved intervals of length at least seven.
\end{lemma}
\begin{proof}
Use the same translated intervals and moving cut $c$, initially $X+a$. For a translated interval $[l,r]$ of length $b'$ do the following.
\begin{enumerate}
\item If $c\le r-2$, give this and all later intervals to the second arm and stop.
\item If $c\ge l+1+b'$, give this interval to the first arm, subtract $b'$ from $c$ and continue.
\item Otherwise give the first three points to the first arm and the rest to the second. Subtract three from $c$, give all later intervals to the second arm and stop.
\end{enumerate}
In the third case the old cut lies in $[r-1,r+1]$, so the new cut lies in $[r-4,r-2]\subseteq[l+1,r-2]$. Thus every first-arm piece begins at an $l$ with final cut $c\ge l+1$, and every second-arm piece ends at an $r$ with $c\le r-2$. All pieces have at least three points. As before the shortened arms are positive, since $l\ge R\ge X+1$ and $r\le X+R-1$.

Suppose $c<X+R$. Use the separate intervals as in Lemma~\ref{lem:gaps396}. For a first-arm piece, use the first two points if the traversal is straight. For a folded upper traversal use the first and third points if $c\ge l+2$, and the first two if $c=l+1$, since the fold joins the two highest positions. If $l=X+1$ for the positive order, the first point is the branch itself. Its first jump goes to $l+2$ when available and to $l+1$ otherwise, as required. For a second-arm piece use the last two points in a straight traversal. In a folded lower traversal use the last and third-last points when $c\le r-3$, and the last two when $c=r-2$, using the fold at the bottom.

If $c\ge X+R$, all intervals belong to the first arm. The consecutive middle path contains $[X+4,X+R-4]$. Each translated interval intersects this path in at least two points. Indeed at most three points can be lost at either end, and an interval meeting both excluded ends contains the entire displayed range. Choose adjacent points in the intersection. The replacements now follow exactly as in Lemma~\ref{lem:gaps396}. In particular an edge using the branch as an endpoint is replaced by a path starting at that same branch.
\end{proof}

\begin{lemma}[Decrease of the join cost]\label{lem:cost398}
Write $v=K+z$, where either $z=0$ and $v\ge15$, or $z=4$ and $v\ge31$. Suppose $9\le n<g(v)$. There are offsets $a,w\in[0,n-2]$ and integers $b,t\ge0$ with
\[
 b+t=K,\qquad b,t\in\{0\}\cup[7,\infty),\qquad
 |a-w|\ge4,\qquad |a-w|\text{ and }n+b+z-w\text{ dyadic}.
\]
For $u=t+a$ one can require either
\[
 g(u)\le9
 \quad\text{or}\quad
 \begin{cases}
 g(u)\le g(v)-n,\\
 (a=0,\ u\ge15)\ \text{or}\ (a=4,\ u\ge31).
 \end{cases}
\]
\end{lemma}
\begin{proof}
For $v<127$ the assertion uses a finite check. For each $z$ in the statement, loop over the indicated $v$ up to 126 and $9\le n<g(v)$. For $w=0,\ldots,n-2$ try $a=w\pm B$ with $B=4,8,16,32$, and set $b=D+w-n-z$, $t=K-b$ for $D=2,4,8,16,32,64$. Retain precisely the choices satisfying the assertion. These ranges suffice since $v+n\le127$ and $n\le64$. The numbers of inputs and successes are both $1932$ for $z=0$ and both $1896$ for $z=4$. The witnesses and independent checker are in \texttt{anc/binary398}.

For $v\ge127$ write $D(v)=2L$, so $L\ge128$ and $L-1\le v\le2L-2$. Set
\[
             r=v+n-L,\qquad J=L-r=g(v)-n .
\]
Then $8\le r\le L-1$, $1\le J$ and $n\le L$. In each of the following choices set $b=D+w-n-z$, $t=K-b$.

If $r\le26$, take $D=L/2$, $w=0$, $a=4$. Here $n\le27$, so $b\ge L/2-31$, $t=L/2+r$ and $31\le u=L/2+r+4\le L-2$. Thus $g(u)\le L-u\le J$.

Now let $r\ge27$ and take $D=L$. If $J\le5$, use
\[
 w=\max(4,n+z+7-L),\qquad a=w-4 .
\]
Then $4\le w\le11$ and $w\le n-2$. We have $b\ge7$, $t=r-w\ge16$, $u=r-4$, and $g(u)\le L-u=J+4\le9$.

Finally for $J\ge6$ take
\[
 w=\max(0,n+z+7-L),\qquad a=w+4 .
\]
Here $w\le11$, $a\le n-2$, $b\ge7$, $t=r-w\ge16$ and $31\le u=r+4\le L-2$. Hence $g(u)\le L-u=J-4$. If $w=0$ this gives the second alternative. If $w>0$ then $n>L-z-7$, whence $J=2L-v-n\le z+7\le11$ and the first alternative holds.
\end{proof}

\begin{theorem}[Unrestricted length and sizes above the threshold]\label{thm:chain398}
Let a continuation admit shift $s$. For any nonempty finite list of blocks of sizes $N_1,\ldots,N_q\ge9$ in order of prepending, assume only $g(s)\le N_1$. All positive arm splits are allowed independently. The resulting core admits a common shift, leaving the continuation intact, and its full binary completion has template complexity two. In particular there is no further size condition from shift zero.
\end{theorem}
\begin{proof}
Induct on the number of blocks, allowing the empty list to preserve its input. Write $N=N_1$, $d=D(s)$ and $y=N+s-d\in[0,N-2]$. A placement of the first block with output of cost at most nine allows immediate induction. For $y<8$ use spacing four with output $y+4$ or $y-4$ in $[0,7]$. Otherwise let $R$ be the largest power at most $y$ and $k=y-R$. For $k=R-1$ use output $y-4$ of cost five. In the remaining cases try $k$, using Lemma~\ref{lem:all391}. Thus it remains to treat
\[
                g(k)>9,\qquad 15\le k\le R-2,\qquad D(k)\le R .
\]
In particular $R\ge32$. If the list ends or the next size is at least $g(k)$, use this placement and induction.

Otherwise reserve $k$ positions from the first block. Its shortened order has length $R+d-s$ with branch offsets $p,R+p$. We build the following blocks to its left. Initially $K=k$, $z=0$, $S=0$. At an unfinished stage $K$ positions remain unassigned, the current leftmost block has root at relative index $z+p$, and $S$ is the sum of the sizes of the following blocks already placed. If all remaining positions were put at the far left, the output shift would be $v=K+z$. Maintain the input conditions of Lemma~\ref{lem:cost398} and
\[
                              S+g(v)\le g(k).
\]
If the next size $n$ is smaller than $g(v)$, use that lemma. Put $b$ reserved positions immediately to the left of the current order and the new block immediately to their left, at offsets $a+p,w+p$ by Lemma~\ref{lem:all391}. The joining difference is $n+b+z-w$. Update $(S,K,z)$ to $(S+n,t,a)$. The new tentative shift is $u=t+a$. Stop if $g(u)\le9$. Otherwise the second alternative preserves the invariant. Also stop whenever the list ends or the next size is at least the current cost.

At every insertion, including the final one, the new total size of following blocks satisfies $S+n< S+g(v)\le g(k)$ in the old notation. Consequently at termination $X=k+S<D(k)\le R$. Put the remaining $K$ positions at the far left. All nonempty reserved intervals have length at least seven, their total length is $k$, and the occupied blocks retain their joins. Each contributes four alternating signs of the prescribed type. Lemma~\ref{lem:seven398} therefore fills all intervals, giving the tentative shift as the actual shift. The shortened block joins the original continuation by length $d$. If blocks remain, their first size is at least the output cost. Induction now applies to a strictly shorter list. Theorem~\ref{thm:full-core-reduction} gives the completion assertion.
\end{proof}

\begin{corollary}[A chain ending in a fork]\label{cor:fork398}
Start with a terminal fork having any two positive arm lengths. Prepend any number of adjacent pairs of branches with simple side arms of lengths $a_i,b_i\ge1$, without unary connectors. If $a_i+b_i\ge7$ for each pair, the full binary completion has template complexity two.
\end{corollary}
\begin{proof}
The fork has shift zero by the explicit orders in Lemma~\ref{lem:signed-one-branch}. Each added block has size $a_i+b_i+2\ge9$. Apply Theorem~\ref{thm:chain398}, or the full-core reduction directly for the fork alone.
\end{proof}

The lower threshold is a sufficient hypothesis. This argument does not classify chains containing smaller blocks or arbitrary branching cores.

\subsection{Smaller blocks by spacing two}

We now allow every size from seven onwards and both unequal splits at size six. The new issue is that two branch positions may have to be just two apart. The finite witnesses for this subsection are in \texttt{anc/binary399}.

\begin{lemma}[Interior spacing two]\label{lem:two399}
For $N\ge8$ and $1\le x\le N-5$, both block orders exist with branches at $x+p,x+2+p$ for any positive split. At size seven, for $x=0,1,2,3$ respectively, the same conclusion holds except possibly when the arm on the lower branch has length $2,1,4,3$ respectively. At size six every $0\le x\le2$ works for unequal splits.
\end{lemma}
\begin{proof}
The small claims are certified directly by the lists in \texttt{tiny.txt}. For $N\ge8$ translate the negative order to $[-t,2+h]$ with branches zero and two. Here $t=x\ge1$, $h=N-3-x\ge2$ and $t+h\ge5$. Write $A,B$ for the arms on the lower and upper branches. One terminal must be at one and the other above two. Reflection and exchange of arms give the positive construction using negative parameters $h-1,t+1$, which satisfy the same bounds.

Reduce each exterior size greater than seven to six or seven of its parity, obtaining $T,H$. Call a side available if its reduced size is six or seven. Let $e_j$ be the edge joining the points at distances $j,j+1$ inwards from that exterior endpoint. The following finite assertion uses $1\le T\le7$, $2\le H\le7$, $T+H\ge5$. For each parity there is a pivot $m$ of that parity in $[1,T+H]$. For every $a_0$ of this parity in the same interval there is a negative order with arm lengths $a_0,T+H+1-a_0$ and the following marks on each available side.
\begin{itemize}
\item At $a_0=m$, the arms contain $e_0,e_2$ in either assignment, one edge each.
\item Below the pivot $B$ contains one of $e_0,e_2$. Above the pivot $A$ contains one of them.
\end{itemize}
The 346 rows of \texttt{seeds.txt} certify the assertion. Each row gives $T,H,m,a_0$, two mark codes and the two arm paths. Codes zero and one put $e_0$ on $A$ and $B$ respectively. Codes two and three additionally put $e_2$ on the other arm. A missing requirement is encoded by $-1$. The verifier checks the actual edges and all keys.

Let $a$ be the target length of $A$, take its parity, and write $E=t-T+h-H$. If $a<m$, start at $a_0=a$ and give all growth to $B$. If $a>m+E$, take $a_0=a-E$ and give all growth to $A$. Otherwise start at the pivot and distribute $a-m$ units of growth for $A$ between the two sides in even amounts within their capacities $t-T,h-H$. This is possible by filling the first capacity as far as possible. Give the remaining growth to $B$. The marked-edge insertions of Lemma~\ref{lem:four390} realize these allocations independently at each end and preserve both terminals.
\end{proof}

In what follows an allowed block has size at least seven or size six with unequal arms. Use spacings from Lemmas~\ref{lem:all391} and~\ref{lem:two399}, assigning the arm lengths according to the order of the branches.

\begin{lemma}[Smaller gaps and smaller costs]\label{lem:cost399}
The following two changes are valid.
\begin{enumerate}
\item Lemma~\ref{lem:seven398} works with $R\ge16$, $k\ge7$, $S\ge6$, $X=k+S\le R-1$ and every reserved interval of size at least six.
\item In Lemma~\ref{lem:cost398} allow $z=0,v\ge7$ or $z=4,v\ge21$, and let $n<g(v)$ be the size of an allowed block with its split specified. Require $b,t$ to be zero or at least six. Allow the spacings just described for offsets $a,w$ in place of the lower bound four. With $u=t+a$, the output alternatives become
\[
 g(u)\le6\quad\text{or}\quad
 g(u)\le g(v)-n\ \text{ and }\
 ((a=0,\ u\ge7)\ \text{or}\ (a=4,\ u\ge21)).
\]
\end{enumerate}
\end{lemma}
\begin{proof}
For the first assertion use the same scan. In the split case $r-4\ge l+1$ still holds for six points, and each piece has at least three points. In the middle-path case an interval meeting only one excluded end retains at least three points. An interval meeting both contains the entire middle range of length $R-7\ge9$. The argument for the replacements is unchanged.

For the second assertion, when $v<127$ use the enumeration of Lemma~\ref{lem:cost398} starting at $n=6$ and allowing spacing two when certified above. Test each allowed split for sizes six and seven and a single split-independent condition for $n\ge8$. There are 5126 inputs. The file \texttt{transitions.txt} supplies one witness for each, in the order $v,z,n,f,a,w,b,t$, where $f$ is the first branch's arm length, encoded as zero for the split-independent cases.

For $v\ge127$ keep $D(v)=2L$, $r=v+n-L$, $J=L-r$ and $b=D+w-n-z$, $t=v-z-b$ as before. Now $r\ge5$. If $r\le26$ the same choice $D=L/2$, $w=0$, $a=4$ works, since $n\le27$, $u=L/2+r+4$ and $g(u)\le L-u\le J$.

Otherwise take $D=L$. If $J\le2$, use $w=\max(4,n+z+6-L)$ and $a=w-4$. Then $g(u)\le J+4\le6$. For $3\le J\le5$ use spacing two as follows.
\begin{itemize}
\item For $J=3$ set $w=\max(3,n+z+6-L)$ and $a=w-2$.
\item For $J=4,5$ set $w=\max(1,n+z+6-L)$ and $a=w+2$.
\end{itemize}
For $n\ge8$ both positions are interior. At size six the unequal split works directly. At size seven, if the specified split is exceptional for the chosen spacing-two placement, increase both offsets by one. The lower position then changes from one to two, with a different exceptional arm length. In these cases $u=r-2$ or $r+2$ respectively, so $u\le L-2$ and $g(u)\le5$.

Finally for $J\ge6$ use $w=\max(0,n+z+6-L)$ and $a=w+4$. Then $31\le u=r+4\le L-2$ and $g(u)\le J-4$. For $w=0$ this gives the second alternative. Otherwise $J\le z+6\le10$ and the cost is at most six. In all cases with $D=L$, $w\le10$, $b\ge6$, $t=r-w\ge17$ and the offsets lie in $[0,n-2]$.
\end{proof}

\begin{theorem}[Chains down to size seven and unequal pairs at six]\label{thm:chain399}
Theorem~\ref{thm:chain398} holds for any finite nonempty sequence of allowed blocks. In particular, from shift zero there are no restrictions on their order or number.
\end{theorem}
\begin{proof}
Use the induction of Theorem~\ref{thm:chain398} with stopping cost six. For the first block let $y=N-g(s)$. When $y<8$ use spacing four with $k=y+4$ for $y\le2$ and $k=y-4$ for $y\ge4$, whenever these positions are in range. For $y=3$ use $k=1$. The small exceptions to these instructions occur only at sizes six and seven. At six use $k=y-2$ for $y=2,3$ and $k=3$ for $y=1$ if necessary. At seven and $y=2,3$ use one of $k=y\pm2$. For each $y$ the two orientations exclude different first-arm lengths by Lemma~\ref{lem:two399}. These choices give $k\le6$ and $g(k)\le6$.

For $y\ge8$ use the same largest power $R\le y$ and $k=y-R$ as before, taking $y-4$ instead if $k=R-1$. Whenever the next size is less than $g(k)$ we therefore have $k\ge7$, $k\le R-2$ and $R\ge16$. Start the reserved-interval construction at $(K,z)=(k,0)$. Lemma~\ref{lem:cost399} preserves exactly the invariant $S+g(K+z)\le g(k)$ on every continuing step. The last insertion still gives $X<R$. Its first assertion fills the reserved intervals. The first unprocessed block, if present, accepts the resulting shift, proving the induction.
\end{proof}

\begin{corollary}[Paired arms on an adjacent chain]\label{cor:arms399}
In Corollary~\ref{cor:fork398} it suffices that each pair of arm lengths have sum at least five or be $(1,3)$ or $(3,1)$.
\end{corollary}
\begin{proof}
Use the shift-zero fork construction from Corollary~\ref{cor:fork398}. Each prepended block has size $a_i+b_i+2\ge7$ or is a size-six block with unequal arms. Theorem~\ref{thm:chain399} therefore applies whenever there is at least one block. The fork alone is already covered by Corollary~\ref{cor:fork398}.
\end{proof}

There is a limitation at the equal split $(2,2)$. In a single consecutive block of size six following shift four, the join must be eight, so the second branch has offset two. The first must have offset zero or four. With offset zero in the negative order the two terminals must include position one. Direct enumeration of the four free positions for the two arms shows that the two signs cannot both be realized at this spacing. Reflection gives the same obstruction for offset four. The check in \texttt{anc/binary399} includes both orientations. This only concerns the prescribed incoming shift and placement. It does not settle chains from shift zero containing equal pairs at six.

\subsection{Equal pairs by retaining several shifts}

A prescribed shift can prevent a single placement even though another order of the same continuation permits it. We retain a set of shifts, each witnessed by its own pair of orders.

\begin{theorem}[Chains including equal pairs]\label{thm:chain400}
Start with any continuation admitting shift zero. Prepend a nonempty finite sequence of two-branch blocks with arbitrary positive arm splits. Each size may independently be
\[
 6\le N\le49,\qquad N=P+3,\qquad\text{or}\qquad N=P+Q,
\]
where $P,Q$ are powers of two with $P\ge64$ and $4\le Q\le P$ (only $P$ is needed in the middle case). The resulting core admits a common shift at most 46 and its full binary completion has template complexity two. In particular the pair $(2,2)$ may occur arbitrarily often and in any positions in these chains.
\end{theorem}
\begin{proof}
For a block of size $N$ and first arm length $f$, let $F(S)$ collect the following outputs $a$ from inputs $s\in S$. Choose a power of two $d\ge2$ and put $w=N+s-d$. Require $0\le a,w\le N-2$. Use any dyadic distance $|a-w|\ge4$ by Lemma~\ref{lem:all391}. Also allow distance two with $x=\min(a,w)$ in these cases:
\begin{itemize}
\item $N\ge8$ and $1\le x\le N-5$,
\item $N=7$ and the lower arm length ($f$ if $a<w$, otherwise $5-f$) differs from entry $x$ of $(2,1,4,3)$ indexed from zero,
\item $N=6$ and either $f\ne2$ or $x=1$.
\end{itemize}
These follow from Lemma~\ref{lem:two399} except for the equal split at $x=1$. For that split the negative branches at $1,3$ have paths $(0,2),(4,5)$ after the roots, and the positive branches at $2,4$ have paths $(1,0),(5,3)$. In both signs the join has length $N+s+p-(w+p)=d$. Thus if every member of $S$ is attainable then every member of $F(S)$ is attainable, with the original continuation unchanged.

Here is the finite family used for induction. Write $[i,j]_2=\{i,i+2,\ldots,j\}$. Take
\[
 \{0\},\quad\{1\},\quad [2,6]_2,\quad [3,11]_2,\quad
 \{2,10\}\cup[14,22]_2\cup\{26\}\cup[30,46]_2
\]
and for each $2\le i\le7$ take both sets
\[
 \{i\}\cup[i+4,i+20]_2,\qquad
 \{i\}\cup[i+4,i+12]_2\cup\{i+16\}\cup[i+20,i+36]_2.
\]
For each of these 17 sets $S$, $F(S)$ contains a family member for every size from six through 49. The finite check is given in \texttt{anc/binary400/verify.py}. To reproduce it, loop over $s\in S$, $d=2,4,8,16,32,64$ and $a=0,\ldots,N-2$, marking the outputs passing the above tests. Check whether some listed set consists entirely of marked outputs. The bound $N+s\le95$ suffices. There are 49 cases per set, counting three and four splits at six and seven and one test per larger size.

For $P+3$ use only $d=P$, hence $w=s+3$. The same check with $N=67$, $d=64$ succeeds for all 17 sets. The same offsets remain valid for every larger $P$ since the upper bounds only increase. For $P+Q$ take $d=P$, $w=s+Q$, $a=s$. This preserves every shift since $s\le46\le P-2$.

Starting from $\{0\}$ retain a contained family member after each step. Backtracking from any retained final shift selects compatible orders throughout. The full-core reduction gives the assertion on template complexity as in Theorem~\ref{thm:chain398}.
\end{proof}

\begin{corollary}\label{cor:chain400}
For a terminal fork as in Corollary~\ref{cor:fork398}, any number of adjacent pairs with arm sums from four through 47 may be prepended, with the same template complexity two. The two unbounded size families of Theorem~\ref{thm:chain400} may be interspersed freely.
\end{corollary}
\begin{proof}
The terminal fork admits shift zero and each pair adds its arm sum plus two vertices.
\end{proof}

The finite range here does not impose a necessary upper bound.

\subsection{Joint placements among blocks of unbounded size}

Write $E$ for the size-six block with split $(2,2)$. Consecutive blocks may be placed together, with their arm paths interleaved. We list blocks in order of prepending, so their branches occur in reverse block order along the spine from the new root.

\begin{lemma}[Joint orders]\label{lem:joint401}
Consider the lists $EB,BE$ for any block $B$ of size six through 18, and $EBE$ for any $B$ of size six through 12. Allow all positive splits, including $B=E$. Let $n$ be the total size. Use offsets $a+p,w+p$ for the first and last spine vertices in sign $p$, with the last meeting the continuation. Both signed orders exist for the following choices:
\begin{enumerate}
\item for every $0\le w\le n-2$, some $a$ with $g(a)\le6$,
\item $(a,w)=(1,3),(3,1)$, at least one of $(4,0),(2,0)$ and at least one of $(0,4),(1,5),(2,6)$.
\end{enumerate}
\end{lemma}
\begin{proof}
The certificates in \texttt{anc/binary401/orders.jsonl} are indexed by the arm lengths in spine order. There are $2\sum_{m=6}^{18}(m-3)-1=233$ distinct four-arm lists and $\sum_{m=6}^{12}(m-3)=42$ six-arm lists. For each offset pair and sign read successive segments consisting of a branch followed by its arm. Check that they partition $[0,n-1]$, that consecutive branches and all steps on each rooted arm have dyadic differences, and that the branches and arm ends in increasing order alternate, starting with a branch for $p=0$ and an arm end for $p=1$. The verifier checks the two extreme spine offsets and the stated coverage. These checks suffice since each list has equally many branches and arm ends, and only the extreme spine vertices have external joins.
\end{proof}

\begin{lemma}[Insertion of a joint order]\label{lem:insert401}
In part two of Lemma~\ref{lem:cost399} also allow $z=2$ with $v\ge21$, and permit any list from Lemma~\ref{lem:joint401} as the inserted object, using its total size $n<g(v)$ and certified offsets. In the continuing alternative replace $a=4$ by $a\in\{2,4\}$ with the same bound $u\ge21$.
\end{lemma}
\begin{proof}
For $v<127$ the verifier loops over the three possible $z$, all admissible $v,n$ and the certified pairs. For single blocks it uses the spacing rules of Lemma~\ref{lem:cost399}, with one split-independent test at each size at least eight. For each pair test powers $D=2,4,\ldots,128$, setting $b=D+w-n-z$, $t=v-z-b$, $u=t+a$. Require $b,t$ to be zero or at least six and test the two output alternatives directly. Every input has a witness.

For $v\ge127$ the proof of Lemma~\ref{lem:cost399} for single blocks works unchanged since it uses only $0\le z\le4$ in the estimates. For joint orders use its notation $D(v)=2L$, $r=v+n-L$, $J=L-r$. Here $L\ge128$, $12\le n\le24$, $r\ge11$. For $r\le26$ take $D=L/2$, $w=0$ and a certified $a\in\{2,4\}$. Then $b\ge34$, $t=L/2+r$, $21\le u\le L-2$ and $g(u)\le L-u\le J$.

Otherwise take $D=L$, so $t=r-w$ and $u=r+a-w$. For $J\le2$ take a certified pair with $a-w=-4$ and $w\le6$. For $J=3$ use $(1,3)$, and for $J=4,5$ use $(3,1)$. Then $2\le L-u\le6$, giving the stopping alternative. For $J\ge6$ take $w=0$ and a certified $a\in\{2,4\}$. Now $29\le u\le L-2$ and $g(u)\le J-a\le J$. Throughout this second range $b\ge100$ and $t\ge21$.
\end{proof}

\begin{theorem}[Joint placements with unrestricted surrounding sizes]\label{thm:chain401}
Partition a nonempty sequence in order of prepending into single blocks allowed in Theorem~\ref{thm:chain399} and lists from Lemma~\ref{lem:joint401}. Let a continuation admit shift $s$ with $g(s)$ at most the total size of the first part. The enlarged core admits a common shift with the continuation intact, and its full binary completion has template complexity two.
\end{theorem}
\begin{proof}
Induct on the number of parts. If the first part is joint, set $w=n-g(s)$. The join is $D(s)$ and Lemma~\ref{lem:joint401} gives an output of cost at most six, accepted by any next part. Otherwise start as in Theorem~\ref{thm:chain399}. In its reserved-interval construction apply Lemma~\ref{lem:insert401} to each subsequent part of size less than the current cost. The additional continuing state has $K=u-2\ge19$. As before the join is $n+b+z-w$, and $S+g(K+z)\le g(k)$ persists at each continuing step. Even on the last insertion the strict size test gives $S+n<g(k)$ before updating $S$, so $X<R$. All nonempty reserved intervals still have size at least six. Only the first part supplies their internal vertices, and it is a single block. Thus the same filling argument applies without changing any joint order. The remaining parts accept the output by the stopping rule, and the full-core reduction finishes the proof.
\end{proof}

\begin{corollary}\label{cor:chain401}
From shift zero allow arbitrary sizes at least six and arbitrary positive splits provided each isolated $E$ has a neighbor of size at most 12. In particular any runs of $E$ of length at least two can be interspersed among arbitrary non-$E$ blocks. The conclusion also holds for a terminal fork with these adjacent pairs as in Corollary~\ref{cor:fork398}.
\end{corollary}
\begin{proof}
Partition runs of length at least two into twos and threes. Assign each isolated $E$ to one eligible neighbor. A neighbor chosen twice gives $EBE$, and one chosen once gives $EB$ or $BE$. The resulting parts are disjoint. Use Theorem~\ref{thm:chain401} and the shift-zero orders for a terminal fork.
\end{proof}

The partition criterion also accepts a single isolated $E$ beside a block of size up to 18 if that neighbor is available. An isolated $E$ between two arbitrarily large blocks remains outside this argument.
\subsection{An isolated equal pair after a large block}

Here $E$ again denotes the block with arms $(2,2)$. The freedom to increase the first joining distance lets us place $E$ even when neither neighbor has bounded size.

\begin{lemma}[Choice of the first join]\label{lem:join402}
Put $d=D(s)$ and $y=N+s-d$. Suppose that
\[
 y\ge h(d),\qquad
 h(2)=17,\quad h(4)=h(8)=73,\quad h(d)=9d\quad(d\ge16).
\]
There is a power of two $q\ge d$ such that $Y=N+s-q\ge8$ and, for the largest power $R\le Y$ and $k=Y-R$,
\[
 k\notin\{7,8,9\},\qquad g(k)\ne4.
\]
\end{lemma}
\begin{proof}
Set $L=\max(16,d)$. For $d<16$ first set aside $y<256$ for the finite check below. Take the largest power $P\le y$ and write $x=y-P$. Use $q=d$ if $x$ passes both tests. If it fails and $x<2L$, take $q=4L$. Then
\[
 3P/4\le Y=P+x-4L+d<P-L.
\]
Indeed, for $P\ge16L$ the lower bound follows from $4L\le P/4$. The only other case is $P=8L$, where $d=L$ and $y\ge9d$ gives $x\ge L$. Thus $R=P/2$, $k\ge P/4\ge32$ and $g(k)=P-Y>L$.
If $x$ fails a test and $x\ge2L$, then $x=T-4$ for a power $T\ge4L$. Take $q=2d$. Now $R=P$, $k=T-4-d>T/2$ and $g(k)=4+d$.

For clarity, the finite check for $d=2,4,8$ covers the entire range $h(d)\le y<256$, including the boundary $P=128$. Try $q=d,2d,4d,\ldots$ up to $y+d-8$, compute $Y=y+d-q$ and test the remainder as stated. Each input succeeds, as checked in \texttt{anc/binary402/verify402.py}.
\end{proof}

\begin{theorem}[An unrestricted first pair of blocks]\label{thm:isolated402}
Let a continuation admit shift zero. Prepend any block $B$ of size $N\ge6$, then $E$, then any possibly empty sequence partitionable as in Theorem~\ref{thm:chain401}. All splits of $B$ are allowed. The resulting core admits a common shift with the continuation intact, and its full binary completion has template complexity two. The same conclusion holds from shift $s$ when $N-g(s)\ge h(D(s))$.
\end{theorem}
\begin{proof}
For shift zero and $N\le18$ use the joint part $BE$. Otherwise Lemma~\ref{lem:join402} applies since $g(0)=2$. Place the last branch of $B$ at $Y+p$, giving join $q$. Use first offset $k$, except that for $k=R-1$ use $Y-4$ of cost five. Both spacings are covered by Lemma~\ref{lem:all391}.

If the resulting shift $v$ has cost at most six, that cost belongs to $\{2,3,5,6\}$. In this order use the following first and last offsets for $E$:
\[
 (0,4),\quad(1,3),\quad(3,1),\quad(4,0).
\]
The join is $D(v)$ and the orders follow from spacing four or the explicit central orders in Theorem~\ref{thm:chain400}. Each output costs at most six, so the suffix is accepted.

Otherwise $v=k\ge15$, since the only smaller shifts with cost above six are seven, eight and nine. We have $k\le R-2$, $D(k)\le R$ and $R\ge32$. Start the reserved intervals of Theorem~\ref{thm:chain401} with $K=k$, $z=S=0$. Only the first insertion, that of $E$, needs an additional argument. In the notation of Lemma~\ref{lem:insert401} use $n=6$ and the four offset pairs above. For $15\le k<127$ with $g(k)>6$, test each pair and $D=2,4,8,\ldots,128$, putting $b=D+w-6$, $t=k-b$, $u=t+a$. Require $b,t$ to be zero or at least six and either
\[
 g(u)\le6\quad\text{or}\quad g(u)\le g(k)-6
 \quad\text{with}\quad (a=0,\ u\ge7)\ \text{or}\ (a=4,\ u\ge21)
\]
where the offset condition applies only to the continuing alternative. The verifier finds a witness in every case.

For $k\ge127$ use the formulas of Lemma~\ref{lem:cost399} with $z=0,n=6$. Indeed $L\ge128$ there, so $n+z+6-L<0$. For $r\le26$ the pair is $(4,0)$. Otherwise for $J\le2$, $J=3$, $J=4,5$ and $J\ge6$ respectively the pairs are exactly the four displayed above. Thus all numerical estimates carry over.

After this insertion only parts covered by Lemma~\ref{lem:insert401} remain. Continue while the next size is smaller than the current cost. The invariant $S+g(K+z)\le g(k)$ at continuing stages gives $k+S<R$ after the last insertion. The filling argument uses only $q\ge s+2$ and $N-k=R+q-s$, so it applies also to the increased join. Finish by Theorem~\ref{thm:chain401} if any parts remain, and apply the full-core reduction.
\end{proof}

\begin{corollary}\label{cor:repeated402}
From shift zero one may prepend any finite positive number of pairs $B_iE$ followed by a suffix as in Theorem~\ref{thm:isolated402}, provided $N_1\ge6$ and $N_{i+1}\ge20(N_i+5)$, where $N_i$ is the size of $B_i$.
\end{corollary}
\begin{proof}
Apply the theorem with empty suffix until the last pair. Its output shift $s$ is at most $N_i+4$ since both root positions lie within the $N_i+6$ new positions. Hence $d=D(s)\le2(s+1)\le2(N_i+5)$ and $g(s)+h(d)\le\max(81,10d)\le20(N_i+5)$. This suffices for the next pair.
\end{proof}

This does not settle an isolated $E$ at an arbitrary internal position when the preceding block is small relative to the incoming shift.
\subsection{A fixed allowance and repeated isolated equal pairs}

We reduce the size requirement for $BE$ to $N\ge g(s)+42$, independently of $D(s)$. The key is to choose the edges used for two detours in an order that may differ from the order of the reserved intervals.

\begin{lemma}[Two reserved intervals]\label{lem:detour403}
Put $y=N-g(s)\ge42$, let $R$ be the largest power of two at most $y$ and put $k=y-R$. If $k\in\{4,7,8,9,R-4\}$, then prepending any block $B$ of size $N$ and then $E$ gives a common shift of cost at most ten.
\end{lemma}
\begin{proof}
Use zero-based positions in the $N+6$ new places. Write $a$ for the first arm length of $B$. Place its branches at $X+p,X+H+p$ and place $E$ in $[t,t+5]$ at relative offsets $0,4$ before adding $p$. Use
\[
\begin{array}{c|ccc}
 &H&X&t\\\hline
 k\in\{4,7,8,9\}&R/2&H+k+6&k+2\\
 k=R-4&R&R+2&R-10
\end{array}
\]
In the first row $R\ge64$, in the second $R\ge32$. We have $X+H=y+6$, giving join $D(s)$, and the join $X-t-4$ to $E$ is respectively $H$ or eight. The output $t$ has cost at most ten.

The two intervals $[0,t-1]$ and $[t+6,X-1]$ must be filled by internal arm vertices of $B$. For each interval $[u,v]$ we specify a translation $d$ and a window $[l,r]\subseteq[u+d,v+d]$ in which to select edges. Process the long interval first, using the following rows in order within each case.
\[
\begin{array}{c|c|c|c}
 & [u,v]&d &[l,r]\\\hline
 k\le9 &[t+6,X-1]&H &[X+4,R+t-4]\\
       &[0,t-1]&R &[R,R+t-1]\\\hline
 k=R-4 &[0,t-1]&R &[X+4,R+t-1]\\
       &[t+6,X-1]&R &[R+t+6,R+X-1]
\end{array}
\]
For each row put $m=v-u+1$, $A=l-u-d$, $F=v+d-r$, $W=r-l+1$. On the long interval $(A,F,W)$ is $(2,7,H-11)$ or $(6,0,R-16)$ respectively. On the short one $A=F=0$, $W=m\ge6$. Thus $W\ge6+\max(A,F)$ in all cases.

Start the cut at $C=X+a$. For each row, if $C\le r-2$ assign the interval to arm two. If $C\ge l+1+m$ assign it to arm one and subtract $m$ from $C$. Otherwise assign its first
\[
 j=\max(A+3,C-r+2)
\]
points to arm one and the rest to arm two, subtracting $j$ from $C$. Indeed $r-1\le C\le l+m$ before a split, so the width bound gives $j\le m-F-3$ and $l+1\le C-j\le r-2$. Each first-arm piece therefore contains the inverse translates of $l,l+1,l+2$, and each second-arm piece those of $r-2,r-1,r$. Since the left endpoints increase and the right endpoints increase, a second-arm assignment forces the next row entirely onto arm two, and later subtractions preserve the lower bound $C\ge l+1$ for earlier first-arm pieces.

Use Lemma~\ref{lem:all391} on the remaining interval starting at $X$, of length $N+6-X$, with first arm length $C-X$ and spacing $H$. Both shortened arms are positive. Indeed any first-arm assignment leaves $C>X$, and any second-arm assignment leaves $C<X+H$ since $r\le X+H-1$. An unshortened arm retains its original length.

For $C<X+H$ use the edge choices of Lemma~\ref{lem:seven398}. At a first-arm window use $l,l+1$ on a straight traversal, or $l,l+2$ on a folded traversal unless $C=l+1$, when the fold gives $l,l+1$. At a second-arm window use $r-1,r$ on a straight traversal, or $r-2,r$ on a folded traversal unless $C=r-2$, when the fold gives $r-1,r$. For $C\ge X+H$ both pieces belong to arm one and both edges $l,l+1$ lie in the consecutive middle path $[X+4,X+H-4]$. The selected edges are disjoint even where the windows overlap. In the first case the left endpoints differ by $H-k-10\ge13$, and the right endpoints differ by three. If the long interval contributes a second-arm piece, the short one is entirely on arm two.

Replace each edge by a path through its assigned piece, joining the inverse translates of the endpoints by Lemma~\ref{lem:complete-dyadic-endpoints}. A four-point piece cannot have the forbidden middle pair, since each nonzero trimming amount is at least two and a trimmed end requires at least three further points. For an untrimmed end the chosen pair includes that endpoint. The two new connecting steps have length $d$. Terminals are unchanged, so the alternating signs of $E$ precede those of $B$ as required.
\end{proof}

\begin{theorem}[Fixed allowance for an isolated equal pair]\label{thm:fixed403}
Let a continuation admit shift $s$ and let $B$ have size $N$ with $y=N-g(s)\ge42$. Prepend $B$ and then $E$. The resulting shift $u$ can be chosen with
\[
 g(u)\le\max\{10,\lfloor(y+4)/3\rfloor-6\}.
\]
Any suffix partitionable as in Theorem~\ref{thm:chain401} may also be prepended, and the full binary completion has template complexity two.
\end{theorem}
\begin{proof}
Use $R,k$ as in Lemma~\ref{lem:detour403}. If a nonempty suffix starts with a part smaller than ten it starts with a single ordinary block. For the suffix assertion group that block with $E$ by Lemma~\ref{lem:joint401} and apply Theorem~\ref{thm:chain401} starting with $B$. We may therefore assume that the suffix is empty or its first part has size at least ten.

Lemma~\ref{lem:detour403} handles its five remainders. If $g(k)=4$ in any remaining case, then $k=T-4$ for a power $16\le T\le R/2$. Use spacing $R$ and reserve $k$ positions as in Theorem~\ref{thm:isolated402}. Insert $E$ with offsets $(0,4)$, $b=6$, $t=k-6$, so the join is eight. Both gaps have size at least six and $k+6<R$. Lemma~\ref{lem:cost399} fills them. The output $T-10$ has cost two at $T=16$ and ten for $T\ge32$.

Otherwise $q=D(s)$ already satisfies the remainder tests of Lemma~\ref{lem:join402}. Use the proof of Theorem~\ref{thm:isolated402} from the placement at $Y=y$ onwards, including its continuation procedure if a suffix is present. For the pair alone the cost is at most six or at most $g(k)-6$ in the continuing case. In that case $k\le R-2$ and
\[
 g(k)\le\min(k+2,R-k)\le (R+k+4)/3,
\]
by taking weights $2/3,1/3$. This proves the claimed bound and the suffix assertion.
\end{proof}

\begin{corollary}[Arbitrary repetitions at comparable sizes]\label{cor:band403}
From shift zero take any nonempty sequence of blocks, allowing $E$ anywhere. For each non-$E$ block require size at least 64, and for consecutive non-$E$ sizes $N,M$ in the subsequence obtained by deleting all $E$ require
\[
 M\ge42+\lfloor(N+2)/3\rfloor .
\]
Then the full binary completion has template complexity two. In particular, for any integer $L\ge64$, all non-$E$ sizes may be chosen independently from $[L,3L-126]$ with every positive split.
\end{corollary}
\begin{proof}
An initial run of $E$ preserves shift zero by offsets $(0,4)$. Process each non-$E$ block together with the run immediately following it. Its incoming shift satisfies $N-g(s)\ge42$ by induction. For a run of length one apply Theorem~\ref{thm:fixed403}. For no run use spacing $R$ with output $k$ as above, replacing $k=R-1$ by $y-4$ of cost five. The same weighted bound gives cost at most $\lfloor(N+2)/3\rfloor$. For a run of length at least two partition the run into joint parts of two or three copies of $E$ and use Theorem~\ref{thm:chain401} starting with the non-$E$ block. Its construction either ends with a separately placed joint part of cost at most six or ends inside the reserved intervals. In the latter case the continuing cost is bounded by $g(k)$ by the invariant there, or the stopping cost is at most six. Thus the same bound suffices in all cases, proving the induction. The interval assertion follows from $\lfloor(3L-126+2)/3\rfloor=L-42$.
\end{proof}

The fixed allowance does not cover all internal placements when $N-g(s)<42$.
\subsection{All positive splits from size six}

We now remove the allowance in Theorem~\ref{thm:fixed403} for the shift-zero chain problem. We use two different placements of $BE$. When $B$ starts a new sequence, a bounded range of join offsets is handled by extending the right ends of finite orders. When $B$ is inserted into reserved intervals, we choose its output so that $E$ can follow.

\begin{lemma}[Small join offsets]\label{lem:small404}
Suppose $B$ has size $N\ge19$ and $0\le y=N-g(s)<42$. From shift $s$ the two blocks $B,E$ in order of prepending admit an output of cost at most six.
\end{lemma}
\begin{proof}
The last branch of $B$ in the combined order is to be at $y+6+p$, giving join $D(s)$. Outside the set
\[
 \mathcal Y=\{0,1,2,3,12,20,23,24,25,28,36,39,40,41\}
\]
choose $0\le v<y$ with $y-v$ a power of two at least four and $g(v)\in\{2,3,5,6\}$. This finite check is included in \texttt{anc/binary404/verify404.py}. Place $B$ with offsets $v,y$ and use the four choices for $E$ from Theorem~\ref{thm:isolated402}.

For $y\in\mathcal Y$ put $b=\max(19,y+9)$. For each
\[
 \max(19,y+2)\le M\le b+1,\qquad 1\le f\le M-3,
\]
the file \texttt{anc/binary404/orders.txt} supplies two orders with arm lengths $(2,2,f,M-2-f)$ in spine order. Each of the 2929 rows gives $y,M,f$, the common output, a mark code and the two signed lists, each branch immediately followed by its arm. The verifier checks all keys, both permutations, all spine and arm differences, the alternating terminal and branch signs, the last offset $y+6$, and the common output of cost at most six.

For $M\ge b$ let $m$ be the largest integer at most $\lfloor(M-2)/2\rfloor$ of the parity of $f$. Write $x=M+5$ and $e_i=\{x-i,x-i-1\}$. For $f<m$ the second arm of $B$ contains $e_0$, and for $f>m$ the first contains $e_0$. At equality the two arms contain $e_0,e_2$ in either assignment. The verifier checks these edges in both signs. Codes zero and one mark $e_0$ on the first and second arm respectively, codes two and three also mark $e_2$ on the other arm, and $-1$ denotes no requirement.

For $N>b+1$ take $M\in\{b,b+1\}$ of the parity of $N$, and put $h=N-M$. For target first arm length $a$ take the pivot $m$ of its parity. If $a<m$ start at $f=a$ and extend the second arm by $h$. If $a>m+h$ start at $f=a-h$ and extend the first by $h$. Otherwise start at $f=m$ and extend by $a-m$ and $h-a+m$ respectively. All increments are even and nonnegative. While both are positive, insert $x+4,x+3$ on $e_0$ and $x+2,x+1$ on $e_2$, reading the edges from the larger endpoint and reversing the insertions if necessary. Increase $x$ by four and subtract two from both demands. The same marks remain. For a single remaining demand $2j>0$ insert
\[
 x+2,x+4,\ldots,x+2j,\ x+2j-1,x+2j-3,\ldots,x+1
\]
on its marked edge in the same convention. The exterior jumps are two or four, and no terminal or branch moves. This proves the extension.
\end{proof}

Call a shift $u$ suitable for $E$ if $g(u)\ne4$ and $u\notin\{7,8,9\}$. At cost at most six the four direct choices above apply. At higher cost a suitable shift is at least 15.

\begin{lemma}[Successive insertions]\label{lem:successive404}
Under the state and gap conditions of Lemma~\ref{lem:insert401}, with $n<g(v)$, the following insertions satisfy its output alternatives.
\begin{enumerate}
\item For a single block of size $n\ge19$ the output can be required to be suitable for $E$.
\item For $v$ suitable for $E$, the inserted block can be $E$ itself.
\end{enumerate}
\end{lemma}
\begin{proof}
For $v<127$ the verifier enumerates $z=0,2,4$ with the respective lower bounds $7,21,21$ on $v$. In the first case try all offsets in $[0,n-2]$ at dyadic distance at least four or at distance two with lower offset in $[1,n-5]$. In the second case use $(0,4),(1,3),(3,1),(4,0)$. For each pair try powers $D$ from two through 128. With $b=D+w-n-z$, $t=v-z-b$, $u=t+a$, test the gaps, the output alternatives and, in the first case, suitability. All 3558 and 279 inputs respectively have witnesses.

For $v\ge127$ use $D(v)=2L$, $r=v+n-L$, $J=L-r$ as in Lemma~\ref{lem:cost399}. For $E$ its formulas use exactly the four permitted pairs since $n+z+6-L<0$. For $n\ge19$ use the same formulas with the following checks and changes. When $r\le26$ the output $L/2+r+4$ lies strictly above $L/2$ and at least 34 below $L$, hence is suitable. For $r\ge27$ use $D=L$, so $u=r+a-w$. For $J=1,2,3,4,5$ the respective costs are $5,6,5,2,3$.

For $J\ge6$ the usual choice gives $u=r+4\ge31$. It is suitable unless $r+8$ is a power of two. If $J=8$, use $w=\max(1,n+z+6-L)$ and $a=w+2$. Here $n\le r+1=L-7$, so $w\le3$ and spacing two is interior. Both gaps are at least six and $u=L-6$ has cost six. In the remaining exceptional case $T=r+8$ is a power of two strictly below $L$, since $r+8\le L+2$. Thus $64\le T\le L/2$. Take $w=4,a=0$. Now $b=L+4-n-z\ge6$ since $n\le r+1$, and $t=u=T-12\ge52$. The cost is $12\le J$, giving the continuing alternative and suitability.
\end{proof}

\begin{theorem}[Unrestricted chains from size six]\label{thm:all404}
From any continuation admitting shift zero, prepend any finite nonempty sequence of two-branch blocks of sizes at least six with arbitrary positive arm splits. The resulting core admits a common shift, leaving the continuation intact. Its full binary completion has template complexity two.
\end{theorem}
\begin{proof}
An initial run of $E$ preserves shift zero. Partition every other run of length at least two into joint parts of two or three copies, using Lemma~\ref{lem:joint401}. Pair each remaining isolated $E$ with its preceding block $B$ if that block has size at most 18, forming a joint part $BE$. Otherwise keep $B,E$ as two separate parts and designate $B$ to precede $E$. If such an $E$ is immediately followed by an ordinary single part of size below ten, combine it with that part as a joint part instead and remove the designation. These operations are disjoint since a designated block has size at least 19. Thus each remaining separate $E$ follows its designated block and is last or followed by a part of size at least ten.

Induct on the number of remaining parts. We allow input shift $s$ of cost at most the size of the first part. If that part is a separate $E$ whose predecessor has already been processed, require also suitability. Such an $E$ uses the direct orders, and a joint first part uses Lemma~\ref{lem:joint401}. Both outputs cost at most six.

For an ordinary first block without designation start as in Theorem~\ref{thm:chain399}. For a designated first block put $y=N-g(s)$. If $y<42$ use Lemma~\ref{lem:small404} and consume both parts. Otherwise start as in Theorem~\ref{thm:fixed403}. In the cases of Lemma~\ref{lem:detour403} or $g(k)=4$ its construction consumes both parts with cost at most ten, accepted by the next part if present. In the remaining cases the initial choice of shift is suitable, including the replacement of $k=R-1$ by $y-4$.

If the initial single placement accepts the next part, use induction. Otherwise use the reserved intervals of Theorem~\ref{thm:chain401}, starting at $K=k,z=S=0$. Insert each next part of size $n<g(K+z)$ by Lemma~\ref{lem:insert401}, using Lemma~\ref{lem:successive404} for every designated block and every separate $E$. Suitability therefore holds whenever the next part is a separate $E$, whether it is inserted or left for induction. At continuing stages $S+g(K+z)\le g(k)$, and even the last insertion gives $k+S<R$ after updating $S$. The gap filling of Lemma~\ref{lem:cost399} applies to the first single block without altering the later orders. Stop when the list ends or the first unprocessed part accepts the shift. This proves the induction, and the full-core reduction gives the complexity assertion.
\end{proof}

\begin{corollary}[Adjacent pairs with arm sum at least four]\label{cor:all404}
Start with a terminal fork with any two positive arm lengths. Prepend any number of adjacent pairs of branches without unary connectors, each pair carrying two positive simple side arms of total length at least four. The full binary completion has template complexity two.
\end{corollary}
\begin{proof}
The terminal fork admits shift zero by Lemma~\ref{lem:signed-one-branch}. Each pair adds its arm sum plus two vertices. Apply Theorem~\ref{thm:all404}, or the full-core reduction for the fork alone.
\end{proof}
\subsection{Both splits at size five}

Let $A=(1,2)$ and $B=(2,1)$ denote the two ordered arm pairs at size five. The following result allows both throughout an initial sequence, in order of prepending. There is no bound on the number of occurrences.

\begin{theorem}[Mixed chains starting at size five]\label{thm:five405}
Start with a continuation admitting shift zero. Prepend any finite sequence of blocks of sizes five through 19, followed by any finite sequence of blocks of sizes at least six. Either sequence may be empty, and all positive arm splits are allowed. If at least one block is added, the resulting core admits a common shift with the continuation intact and its full binary completion has template complexity two.
\end{theorem}
\begin{proof}
First consider only the sequence with sizes in $[5,19]$. We prove that at least one shift from $H=\{0,1,\ldots,6\}$ is attainable. Retaining only the shifts after the latest block would lose some useful choices. We also retain the shifts before each of the last two blocks, so that either or both can be placed afresh together with the next block.

A letter is an ordered pair of positive arm lengths, of size their sum plus two. There are $\sum_{n=5}^{19}(n-3)=135$ letters. For a word $W$ of one, two or three letters let $n$ be its total size. For $S\subseteq H$, define $F_W(S)$ to contain the $a\in H$ for which a listed placement with offsets $(a,w)$ has $n+s-w$ dyadic for some $s\in S$. The first and last spine positions are $a+p,w+p$ in sign $p$, with the last next to the continuation. Thus this difference is precisely the join. We require $0\le a,w\le n-2$.

For single letters of size at least six use the spacing rules in the proof of Theorem~\ref{thm:chain400}. At five use the following lists. Each branch is followed by its own arm, in order starting at the root.
\[
\begin{array}{c|c|c|c}
 & (a,w)&p=0&p=1\\\hline
 A&(0,2)&0,1,2,3,4&1,0,3,4,2\\
 A&(3,1)&3,2,1,0,4&4,0,2,1,3\\
 B&(1,3)&1,0,2,3,4&2,0,1,4,3\\
 B&(2,0)&2,3,1,0,4&3,4,0,1,2
\end{array}
\]
For two or three letters use only the 77601 certified pairs of orders in \texttt{anc/binary405/orders.txt}, all of total size at most 24. A row starts with the number of branches, then their arm lengths in spine order, then $a,w$ and the two lists in the same convention as the table. To recover the word in prepending order, reverse the order of the arm pairs while keeping each pair intact. The verifier checks both permutations of $[0,n-1]$, both extreme spine positions, all spine and rooted arm differences, and alternation of branches and arm ends starting with a branch for $p=0$ and an arm end for $p=1$. Equal numbers of the two signs ensure that concatenating a placement with the continuation preserves alternation. Only existence of the listed orders is needed.

For a prefix of length $i$ let $T_i$ be the shifts obtained by these placements, with $T_0=\{0\}$ and $T_{-1}=T_{-2}=\varnothing$. If the last two letters are $U,V$ and the next is $W$, set
\[
 T_{i+1}=F_W(T_i)\cup F_{VW}(T_{i-1})\cup F_{UVW}(T_{i-2}),
\]
omitting terms with missing letters. Each term uses a previously constructed order of the appropriate shorter prefix. In particular the two signs use the same input shift and output shift.

Here are the finite induction details. Start a queue with two missing letters and the three sets $(\varnothing,\varnothing,\{0\})$. For each record $(U,V,R,S,T)$ try every next letter $W$, in decreasing size and then increasing first arm length. Compute $Z$ by the displayed recurrence with $(R,S,T)$ in place of $(T_{i-2},T_{i-1},T_i)$. Check $Z\ne\varnothing$. Enqueue $(V,W,S,T,Z)$ unless an earlier record with letters $V,W$ has its three sets contained componentwise in $(S,T,Z)$. All three maps are increasing under inclusion. Thus every actual prefix dominates a retained record with the same last two letters, by induction. The componentwise comparison does not require different prefix lengths to share a single order.

The independent verifier \texttt{anc/binary405/verify405.py} exhausts the queue after 146072 records, including the initial one, and checks all 19719720 extensions. Every output is nonempty. This proves the claim for arbitrary length.

Finally move any initial run of $E=(2,2)$ from the second sequence into the first. The retained output shift has cost at most six. If a second sequence remains, it starts with a non-$E$ block. In the proof of Theorem~\ref{thm:all404} there is therefore no initial $E$ to process, and the induction there starts with a single or joint part of size at least six. Its input hypothesis is satisfied. The full-core reduction gives the conclusion.
\end{proof}

\begin{corollary}[A terminal fork and short side arms]\label{cor:five405}
For a terminal fork with any positive arm lengths, prepend adjacent pairs of branches without unary connectors. In order of prepending, allow arm sums from three through 17 up to and including the last sum three, and any sums at least four thereafter. The full binary completion has template complexity two.
\end{corollary}
\begin{proof}
The fork admits shift zero by Lemma~\ref{lem:signed-one-branch}. Add two to each arm sum to obtain its block size and apply Theorem~\ref{thm:five405}. If no sum is three use Theorem~\ref{thm:all404}, or the fork alone.
\end{proof}

The upper bound 19 comes from the finite family checked here. It is not asserted to be sharp. A size-five block after an arbitrarily large block is still outside the general statement.
\subsection{Unbounded block sizes before the last size five}

We can restart the finite induction of Theorem~\ref{thm:five405} after certain large blocks. The output needed at the end of each stage can be chosen from $\{0,1,2,3\}$, although intermediate computations still use $H=\{0,\ldots,6\}$.

\begin{lemma}[Joint orders with bounded last offset]\label{lem:marked406}
Let $D$ be a block of size $N\ge20$ with any positive split, and let $C$ be one of $(1,2),(2,1),(2,2)$ of size $n$. For $1\le y\le10$, both signed orders of $D,C$ in prepending order exist with last offset $y+n$ and any first offset in
\[
 J(y,C)=
 \begin{cases}
 \{0\},&y+n\text{ even},\\
 \{1,3\},&y+n\text{ odd}.
 \end{cases}
\]
\end{lemma}
\begin{proof}
For $M=20,21$ and every first arm length $1\le f\le M-3$ of $D$, take the pivot $m$ from Lemma~\ref{lem:small404}, namely the largest integer at most $\lfloor(M-2)/2\rfloor$ of the parity of $f$. Use the same marks at the right endpoint $x=M+n-1$. Below the pivot the second arm of $D$ has the outermost edge, above it the first arm has that edge, and at equality the two arms contain $\{x,x-1\}$ and $\{x-2,x-3\}$ in either assignment.

The 1575 pairs in \texttt{anc/binary406/data.txt} certify all these requirements. Each row gives $y,M,f$, the two arms of $C$, the first offset, the mark code of Lemma~\ref{lem:small404}, and the two lists with each branch immediately followed by its arm. The verifier checks coverage, both signed orders including the extreme offsets, and the marks on the last two arms in spine order.

For larger $N$ choose $M$ of the same parity as $N$. For target first length $b$ use the pivot $m$ of its parity. Start at $f=b$ if $b<m$, at $f=b-(N-M)$ if $b>m+N-M$, and at $f=m$ otherwise. Apply the marked insertions of Lemma~\ref{lem:small404} to add $b-f$ vertices to the first arm and $N-M-b+f$ to the second. Only internal vertices are added. All branch positions, including the last offset $y+n$, remain unchanged.
\end{proof}

\begin{lemma}[Restarting the shift sets]\label{lem:restart406}
Suppose the incoming shift is $s\in\{0,1,2,3\}$. Let $D$ have size $N\ge20$ and suppose $N+s=P+y$ for a power of two $P\ge16$ and $0\le y\le10$. Prepend $D$ and then any word of blocks of sizes five through 19. The output can be chosen at most three. The same conclusion holds for the word alone from shift zero.
\end{lemma}
\begin{proof}
At $y=0$ use join and spacing $P/2$, with first offset zero and last offset $P/2$. Indeed $P/2\ge s+2$. This reduces to a word alone from shift zero.

For $1\le y\le10$ start with all output offsets $a\in H$ at dyadic distance at least four from $y$, or at distance two with $\min(a,y)\ge1$. The upper interior bound holds since $N\ge20$. Place $D$ at offsets $a,y$, giving join $P$. For the empty word these choices include an offset at most three except at $y=2$. In that case use first offset two and last offset $P/2+2$, giving join and spacing $P/2$. This extra choice is unnecessary for nonempty words.

Use the recurrence of Theorem~\ref{thm:five405} with the stated starting set in place of $T_0$. At the first letter $C$ only, if $C$ is one of the three letters in Lemma~\ref{lem:marked406}, also include $J(y,C)$ in $T_1$. These additional orders replace the placement of $D$. Their join is $N+n+s-(y+n)=P$. Each later term of the recurrence is applied to a prefix in which $D$ has already been placed. For a word alone start with $T_0=\{0\}$ and use no extra orders.

The finite check in \texttt{anc/binary406/verify406.py} starts a common queue with the word-alone record and the ten records for $y=1,\ldots,10$ in that order. Both preceding letters are missing and the two earlier sets are empty. Process letters in the order of Theorem~\ref{thm:five405}. In each extension check that the output intersects $\{0,1,2,3\}$, keeping the entire output set for further extensions. Use the same componentwise containment test on the last two letters and three sets. After one extension the extra orders are no longer available, so records from different starts may be compared without retaining $y$. The queue exhausts after 165802 records and 22383270 extensions. Monotonicity as in Theorem~\ref{thm:five405} proves the assertion for all lengths.
\end{proof}

\begin{theorem}[Size five with arbitrarily many large blocks]\label{thm:five406}
From a continuation admitting shift zero, prepend a finite sequence with every size in
\[
 \{5,6,\ldots,23\}\ \cup\
 \bigcup_{j\ge5}\{2^j,2^j+1,\ldots,2^j+7\},
\]
then any finite sequence of sizes at least six. All positive splits are allowed and either sequence may be empty. If any block is added, the resulting core admits a common shift with the continuation intact and its full binary completion has template complexity two.
\end{theorem}
\begin{proof}
Move any initial run of $(2,2)$ from the second sequence into the first. In the first sequence take the initial word of sizes at most 19, then partition the rest into stages consisting of a block of size $N\ge20$ followed by the maximal word of sizes at most 19. The initial word admits output at most three by Lemma~\ref{lem:restart406}. At every stage write $N=P+c$ with $0\le c\le7$, using $P=16$ for sizes 20 through 23. Then $y=c+s\le10$, so the lemma preserves the bound three. Finish with the second sequence as in Theorem~\ref{thm:five405}.
\end{proof}

In particular the sequence of splits $(1,16),(1,17),(2,1),(1,2)$ is covered, with sizes $19,20,5,5$.
\subsection{Sixteen consecutive sizes at each power of two}

When large blocks are consecutive, the output of the first need not be at most three. We allow a shift up to seven between such blocks. When small blocks follow a large block, we keep additional possible shifts for that first transition.

\begin{lemma}[Larger last offsets]\label{lem:marked407}
In the notation of Lemma~\ref{lem:marked406}, let $11\le y\le22$ and $N\ge y+9$. For $11\le y\le18$ allow $C=(1,2),(2,1),(2,2)$. For $19\le y\le22$ allow every $C$ of size five, six or seven. Both orders exist at last offset $y+n$ for each first offset in $J(y,C)$, where $n$ is the size of $C$.
\end{lemma}
\begin{proof}
The base sizes are now $M=y+9,y+10$. The 4438 pairs in \texttt{anc/binary407/data.txt} have the format of Lemma~\ref{lem:marked406}. The verifier checks all keys, the permutations, branch and arm edges, alternating signs, offsets and marks on the two arms of the large block. Use the base size of the parity of $N$ and exactly the pivot and marked insertions of that lemma. The extension changes neither extreme offset.
\end{proof}

\begin{lemma}[A larger set of initial shifts]\label{lem:restart407}
Let $D$ have size $N=P+c\ge20$, where $P\ge16$ is a power of two and $0\le c\le15$. From an incoming shift $0\le s\le7$ prepend $D$ followed by any word of sizes five through 19. The output can be chosen at most seven, and at most three if the word is nonempty.
\end{lemma}
\begin{proof}
Put $y=c+s$, so $0\le y\le22$ and $N-y=P-s\ge9$. For $y\le10$ the proof of Lemma~\ref{lem:restart406} still works. Its join $P$ is available, and its smaller join $P/2$ is used only when $y=0,2$, in which cases $s\le2$. For $y\ge11$ and the empty word place $D$ with last offset $y$ and spacing eight for $y\le15$, sixteen otherwise, taking the first offset smaller. The join is $P$ and the output is at most seven.

Suppose now $11\le y\le22$ and the word is nonempty. Start the recurrence of Theorem~\ref{thm:five405} with
\[
 T_0=\{a:0\le a\le\min(24,y+6),\quad |a-y|\text{ is a power of two at least two}\}.
\]
Indeed the last offset is $y$, and even at spacing two both offsets lie between one and $N-3$ by the size bound. Use $H=\{0,\ldots,6\}$ for every subsequent output set. For placements using $T_0$ as input, retest the join $n+s'-w$ for every $s'\in T_0$ and the total size $n$ of the small letters being placed. This includes placements of two or three letters. At the first letter $C$ also include $J(y,C)$ whenever Lemma~\ref{lem:marked407} applies. The corresponding replacement of $D$ has join $P$.

We add one pair of orders to the earlier list. For the word $(1,3),(2,1),(1,2)$ in prepending order, take first and last offsets $1,3$. The two rows below are in spine order, with each branch and its arm grouped together:
\[
\begin{array}{c|cccccc}
 p=0&(1,2)&(9,5,6)&(13,14,10)&(11,12)&(7,15)&(3,4,0,8)\\
 p=1&(2,3)&(6,7,5)&(14,15,11)&(10,9)&(12,13)&(4,8,0,1)
\end{array}
\]
For example, from shift three the join has length $16+3-3=16$. The rows also work from shift 19 with join 32.

The verifier \texttt{anc/binary407/verify407.py} starts the queue with the twelve initial sets in increasing order of $y$, with missing preceding letters and empty earlier sets. It uses the order of letters and the containment test of Theorem~\ref{thm:five405}. After the first extension there are no further special replacements involving $D$, so comparisons between different starts use only the two letters and three shift sets. The queue exhausts after 446213 records and 60238755 extensions. Every extension meets $\{0,1,2,3\}$. The same induction by inclusion proves the claim.
\end{proof}

\begin{theorem}[Size five and intervals of length sixteen]\label{thm:five407}
From a continuation admitting shift zero, prepend any finite sequence of blocks with sizes in
\[
 \{5,\ldots,31\}\ \cup\ \bigcup_{j\ge5}\{2^j,2^j+1,\ldots,2^j+15\},
\]
followed by any finite sequence of sizes at least six. Either sequence may be empty, and every positive split is allowed. If at least one block is added, the enlarged core admits a common shift with the continuation intact and its full binary completion has template complexity two.
\end{theorem}
\begin{proof}
Transfer the maximal initial word of sizes at most 19 from the second sequence to the first. Thus if any second sequence remains, its first size is at least 20. Treat the initial word of sizes at most 19 in the first sequence by Lemma~\ref{lem:restart406}. Then process each block of size at least 20 together with the maximal word of smaller sizes immediately following it in the first sequence. For sizes 20 through 31 take $P=16$. Lemma~\ref{lem:restart407} preserves the bound seven throughout. The final cost is at most nine, so any remaining second sequence starts with a non-$E$ block that accepts the shift in the induction of Theorem~\ref{thm:all404}. Apply the full-core reduction.
\end{proof}

In particular all sizes from five through 47 may be mixed freely.
\subsection{Thirty-two consecutive sizes at each power of two}

We allow shifts through fifteen between consecutive large blocks. After a nonempty word of small blocks we now use the entire output range $H=\{0,\ldots,6\}$.

\begin{lemma}[Joint placements for the wider range]\label{lem:marked408}
In the notation of Lemma~\ref{lem:marked406}, the joint placement with first offset in $J(y,C)$ and last offset $y+n$, for $n$ the size of $C$, exists for each indicated choice in both signs:
\begin{itemize}
\item $12\le y\le15$, $20\le N\le y+8$, and $C=(1,2),(2,1),(2,2)$.
\item $23\le y\le46$, $N\ge y+9$, and every $C$ of size five through seven. For $39\le y\le42$ allow all sizes from five through $51-y$.
\end{itemize}
At $y=39$, $N\ge48$, the three blocks $D,(2,2),(2,1)$ in prepending order also admit offsets $0,50$.
\end{lemma}
\begin{proof}
In \texttt{anc/binary408}, the 40710 pairs in \texttt{data.txt} follow Lemma~\ref{lem:marked406}. The first range is checked directly for each size with mark code $-1$ indicating no insertion. In the second range the base sizes are $M=y+9,y+10$. The 91 pairs in \texttt{special.txt} use the same fields with $(2,1)$ recorded and the intervening $(2,2)$ implicit. The arm lengths in spine order are then $2,1,2,2,f,M-2-f$. The program \texttt{verify408.py} verifies coverage for every split and required offset, checks both permutations, all edges and alternating signs, and checks the prescribed marks on the last two arms for the extendible rows. The pivot and insertions of Lemma~\ref{lem:marked406} on those arms preserve the extreme offsets for every larger size of the same parity.
\end{proof}

\begin{lemma}[Shifts through fifteen]\label{lem:restart408}
Let $N$ be in $[20,31]$ or in $[P,P+31]$ for a power of two $P\ge32$. From shift $0\le s\le15$ prepend a block $D$ of size $N$ and then any word of sizes five through 19. The output can be chosen at most fifteen, and at most six for a nonempty word.
\end{lemma}
\begin{proof}
For $N<32$ use $P=16$ if $N+s<32$ and $P=32$ otherwise. Put $y=N+s-P$. For $P=16$ we have $0\le y\le15$ and $N-y\ge5$. Otherwise $0\le y\le46$ and $N-y\ge17$.

For $y\le10$ the proof of Lemma~\ref{lem:restart406} applies. The join $P$ satisfies $P\ge s+2$. Where the proof needs $P/2$ we have $y=0$ or $2$, hence $s\le P+2-20$ for $P\le32$, and $P/2\ge s+2$ in every case. For $y\ge11$ and the empty word take last offset $y$ and first offset $y-2^{\lfloor\log_2 y\rfloor}$. This gives join $P$ and output at most fifteen. For nonempty words with $11\le y\le22$ and $N-y\ge9$, the proof of Lemma~\ref{lem:restart407} uses only these two bounds and the available join $P$.

The remaining cases fall in Lemma~\ref{lem:marked408}, with $N-y\ge17$ in its second range. Start the recurrence of Theorem~\ref{thm:five405} with all $a$ from zero through $y+2$ in the first range or $y+14$ in the second, subject to $|a-y|$ being a power of two at least two. These are valid first offsets for $D$ at last offset $y$, since even the larger offset is at most $N-3$ and spacing two occurs only in the interior. At the first letter include the additional offsets of Lemma~\ref{lem:marked408} when applicable. At the second letter include zero for its special three-block placement. In each replacement the added size equals the increase in last offset, so the join remains $P$.

Use the small orders of Theorem~\ref{thm:five405} and Lemma~\ref{lem:restart407} together with 260 further pairs in \texttt{triples.txt} in the earlier joint format. The verifier checks both signs of each pair and retests the dyadic join $n+s'-w$ for the total small size $n$, input $s'$ through 60 and last offset $w$. Outputs after the start are restricted to $H$.

The program \texttt{closure.cpp} receives these tables and starts with $y=23,\ldots,46$ then $12,\ldots,15$, with empty histories. Keep every first extension so that the special second step is available. From the second extension onward the last two letters and three successive sets suffice. Use the letter order and componentwise containment test of Theorem~\ref{thm:five405}. The queue exhausts after 788866 records and 106496910 extensions, all with nonempty output. Since subsequent transitions preserve inclusion, the same holds at every length.
\end{proof}

\begin{theorem}[Size five and intervals of length thirty-two]\label{thm:five408}
From a continuation admitting shift zero, prepend any finite sequence of blocks with sizes in
\[
 \{5,\ldots,95\}\ \cup\ \bigcup_{j\ge7}\{2^j,2^j+1,\ldots,2^j+31\},
\]
then any finite sequence of sizes at least six. Either sequence may be empty and all positive splits are allowed. If any block is added, the enlarged core admits a common shift with the continuation intact and its full binary completion has template complexity two.
\end{theorem}
\begin{proof}
Move the maximal initial word of sizes at most 19 from the second sequence into the first. Apply Lemma~\ref{lem:restart406} to the initial word of sizes at most 19. Each subsequent size in the first sequence of at least 20 starts a stage including all immediately following sizes below 20 up to the next such stage. Lemma~\ref{lem:restart408} preserves the bound fifteen. The cost is therefore at most seventeen. Any remaining second sequence begins at size at least 20 and accepts this shift by the non-$E$ step of Theorem~\ref{thm:all404}. Apply the full-core reduction.
\end{proof}

Thus the first size outside the initial range is 96.

\subsection{Two choices before a large block}

The interval of sizes beginning at 64 can be lengthened without new joint orders. The point is to retain a second placement of the preceding prefix until the next size is known.

\begin{theorem}[Free mixing through size 103]\label{thm:five409}
From a continuation admitting shift zero, prepend a finite sequence of blocks of sizes in
\[
 \{5,\ldots,103\}\ \cup\ \bigcup_{j\ge7}\{2^j,2^j+1,\ldots,2^j+31\},
\]
followed by any finite sequence of sizes at least six. Either sequence may be empty and every positive split is allowed. If any block is added, the enlarged core admits a common shift with the continuation intact and its full binary completion has template complexity two.
\end{theorem}
\begin{proof}
Use the stages of Theorem~\ref{thm:five408}. At a stage boundary retain either a shift $s\le7$ or two attainable shifts
\[
                  8\le s\le15,\qquad 32\le t\le39.
\]
Each shift is common to both signs. The two choices may use different orders of the same prefix. The initial word of sizes at most 19 gives the first alternative by Lemma~\ref{lem:restart406}, including shift zero for the empty word.

Let $N$ be the next size of at least 20. For the sizes in Theorem~\ref{thm:five408} use $s$ and the power $P$ chosen in Lemma~\ref{lem:restart408}. For $96\le N\le103$ use $s$ and $P=64$ if $N+s\le110$. Otherwise $s\ge8$, so we can use $t$ and $P=128$. Writing $u$ for the selected shift and $y=N+u-P$, the new cases give respectively
\[
 32\le y\le46,\quad N-y\ge49,
 \qquad\text{or}\qquad
 0\le y\le14,\quad N-y\ge89.
\]
In the second case $P/2=64\ge t+2$. Thus the proof of Lemma~\ref{lem:restart408} applies in both cases. Indeed the first uses the larger range of Lemma~\ref{lem:marked408} and the second uses the proofs for $y\le10$ or $11\le y\le14$ with the required joins available. If a nonempty word of sizes at most 19 follows in this stage, the output is at most six.

For an empty word the same proof gives an output at most seven except possibly at $24\le y\le31$ or $40\le y\le46$. In either interval $P\ge32$ and $N-y\ge17$. Keep last offset $y$ and use the following two first offsets:
\[
\begin{array}{c|cc}
 y & s_{\rm new} & t_{\rm new}\\ \hline
 24,\ldots,31 & y-16 & y+8\\
 40,\ldots,46 & y-32 & y-8
\end{array}
\]
Both are in $[0,N-2]$, each spacing is dyadic and at least eight, and the join is $P$. Lemma~\ref{lem:all391} supplies both orders for each split. The two columns lie in the required intervals, proving the induction.

Finally choose the smaller retained shift. Its cost is at most seventeen, so the remaining sequence, if present, is handled exactly as in Theorem~\ref{thm:five408}.
\end{proof}

For example, from shift zero a block of size 63 gives $y=31$ and the choices 15 and 39. At size 103 the first would give $y=54$ with join 64. The second gives $y=14$ with join 128. At size 104 an incoming shift seven alone gives $y=47$ with join 64, beyond the range used here. This is a limitation of the induction.

\subsection{Isolated blocks of size five among unbounded sizes}

We now allow arbitrarily large sizes with no restriction on their residues near powers of two. We impose a separation condition on the blocks of size five. In prepending order a part consists of a block $B$ of size $N\ge20$, optionally followed by one block $C$ of size five, of either split. The size of a part includes both blocks when present. Write $D(s)$ and $g(s)=D(s)-s$ as in Theorem~\ref{thm:local391}.

\begin{lemma}[Orders for the two-block parts]\label{lem:orders410}
For $BC$ and any $0\le w\le\min(42,N+3)$ there are orders in both signs with last offset $w$ and a common first offset $a\le15$. At $w=0,11$ we may prescribe $a=4,7$, respectively.
\end{lemma}
\begin{proof}
Put $y=w-5$, $h=\max(20,y+9)$. For both splits of $C$, every $\max(20,y+2)\le M\le h+1$ and every first arm length $1\le f\le M-3$ of $B$, the 13458 rows of \texttt{anc/binary410/data.txt} give $y,M,f$, the arms of $C$, $a$, a mark code and both lists in spine order with each arm following its branch. The verifier checks the keys, both permutations, alternating signs, dyadic steps along the spine and rooted arms, and the extreme offsets. For $M<h$ no mark is needed. At $M=h,h+1$ it checks the marks of Lemma~\ref{lem:small404} on the final two arms, with top index $M+4$. Use the base of the parity of $N$ and the pivot and insertions of that lemma. Only internal arm vertices are added and both offsets are preserved.
\end{proof}

\begin{lemma}[A placement near a power of two]\label{lem:near410}
Let $y=N-g(s)=2H+e$, where $H\ge32$ is a power of two and $-5\le e\le5$. From shift $s$ the part $BC$ admits an output of cost at most 18.
\end{lemma}
\begin{proof}
Use the orders of Theorem~\ref{thm:five405} for $C$ with offsets $(a,w)=(3,1)$ for $(1,2)$ and $(2,0)$ for $(2,1)$. Put
\[
 X=H+e+5,\qquad d=\begin{cases}16&e\le2,\\ H&e\ge3,\end{cases}
 \qquad t=X-d-w .
\]
Place $C$ at $[t,t+4]$ and the branches of $B$ at $X+p,X+H+p$. The joins are $d$ and $D(s)$. For $e\le2$ the output is $H+e-9$ of cost at most $9-e$, and for $e\ge3$ it is $e+7$ of cost at most six.

We give the windows for the detours of Lemma~\ref{lem:detour403}. Write $\epsilon=1$ for $e=-5$ and zero otherwise. Use the two rows for the applicable case in the indicated order:
\[
\begin{array}{c|c|c|c}
 & [u,v]&\text{translation }h&[l,r]\\\hline
e\le2 &[0,t-1]&H &[X+1+\epsilon,H+t-1]\\
 &[t+5,X-1]&H &[H+t+5,H+X-1]\\\hline
e\ge3 &[t+5,X-1]&H &[H+t+5,2H+t-4]\\
 &[0,t-1]&2H &[2H,2H+t-1]
\end{array}
\]
For each gap of length $m$ put $A=l-u-h$, $F=v+h-r$, $W=r-l+1$. In the first case the first row gives $(A,F,W)=(e+6+\epsilon,0,H-17-w-\epsilon)$, and the second window is untrimmed of width $11+w$. In the second case the first row gives $(0,w+3,H-8)$ and the second is untrimmed of width $t\ge7$. Thus $W\ge6+\max(A,F)$ throughout, including $H=32$, and every positive trim is at least two.

Start the cut at $q=X+f$, where $f$ is the first arm length of $B$. For $q\le r-2$ assign the gap to arm two. For $q\ge l+1+m$ assign it to arm one and subtract $m$ from $q$. Otherwise give its first $j=\max(A+3,q-r+2)$ points to arm one and the rest to arm two, subtracting $j$. Indeed $r-1\le q\le l+m$ before splitting, and the width bound gives $j\le m-F-3$ and $l+1\le q-j\le r-2$. Both endpoints of the windows increase. Thus a second-arm assignment forces the next gap onto arm two, and the final cut respects every first-arm lower bound.

Place the shortened $B$ starting at $X$ with first length $q-X$ and spacing $H$. Both shortened lengths are positive since any first-arm assignment leaves $q>X$ and any second-arm assignment gives $q<X+H$. For $q<X+H$ use the straight or folded edges at the left and right ends of the windows as in Lemma~\ref{lem:detour403}. For $q\ge X+H$ both gaps belong to arm one and the consecutive pair starting at $\max(l,X+4)$ in each window lies in $[X+4,X+H-4]$. The windows are disjoint for $e\le2$. For $e\ge3$ the left endpoints differ by $H-t-5\ge17$ and the right endpoints by three. Hence the selected edges are disjoint also in this case, since an assignment to arm two in the first row excludes a later assignment to arm one. Each selected edge has its inverse translates in its assigned piece. A four-point piece arising from a split is untrimmed at the selected end and uses that endpoint. Thus Lemma~\ref{lem:complete-dyadic-endpoints} gives the required paths. Joining them to the selected edges by steps $h$ restores the lengths without moving terminals.
\end{proof}

\begin{theorem}[Isolated size five without an upper size bound]\label{thm:isolated410}
A nonempty sequence of parts as above can be prepended to any continuation admitting a shift of cost at most the size of the first part. The continuation is preserved, a common shift exists, and the full binary completion has template complexity two. From shift zero one may also begin with any word of sizes five through 19.
\end{theorem}
\begin{proof}
Induct on the number of parts. An output of cost at most 20 accepts every next part. Let $s$ be the incoming shift and $y=N-g(s)$. If $y\le37$ a two-block part uses Lemma~\ref{lem:orders410} at $w=y+5\ge0$, giving join $D(s)$. For a single block $y\ge0$. At $y<4$ use first offset $y+4$, otherwise subtract the largest power of two at most $y$ from $y$, with last offset $y$. These choices cost at most 17.

For $y\ge38$ let $R$ be the largest power of two at most $y$ and $k=y-R$. A single block uses offsets $k,y$ unless $k=R-1$, when $y-4,y$ give cost five. For a two-block part with $k\le5$ or $k\ge R-5$ apply Lemma~\ref{lem:near410} at the nearer power (the lower case requires $R\ge64$).

In all other two-block cases $6\le k\le R-6$. Start the reserved intervals of Theorem~\ref{thm:chain398} with $k$ places and spacing $R$. Insert $C$ with offsets $a,w$, leaving $b$ reserved places between it and $B$ and $t=k-b$ on its left. The output is $u=t+a$. We require $b=0$ or $b\ge6$, $t\ge6$, and either $g(u)\le20$ or $5+g(u)\le R-k$.
\begin{itemize}
\item If $R=32$ or $k\le R/2-5$, take $b=0$ and the order with $5-w$ dyadic. Then $a\le3$. For $R=32$, $u\le29$ gives cost at most 17. Otherwise $g(u)\le u+2\le k+5\le R-k-5$.
\item Otherwise $R\ge64$. For $k<R/2+6$ use join $d=R/4$ and for $k\ge R/2+6$ use $d=R/2$. Set $b=d+w-5$. Choose $a-w=2$ except for $k\ge R-8$, when we use $-2$. Both choices exist for either split. Here $b,t\ge6$. In the first range $u=k+7-R/4\le R/2-2$ and $g(u)\le R/2-u\le R-k-5$. In the second range with positive difference $u=k+7-R/2\le R/2-2$ gives the same bound. With negative difference $u=k+3-R/2$ has cost at most five.
\end{itemize}

We detail the continuation, since a later two-block part can itself be inserted. Write $S$ for the total inserted size, $K$ for the still available places on the left and $z$ for the current first offset before adding $K$. Initially $(S,K,z)=(0,k,0)$ or $(5,t,a)$. Put $v=K+z$. Unless stopping, $0\le z\le4$ and
\[
                         S+g(v)\le R-k .
\]
For a single block this follows from $k\le R-2$. Stop when the list ends or the next part has size $n\ge g(v)$. Otherwise $20\le n<g(v)$. Write $D(v)=2L$, $r=v+n-L$, $J=L-r=g(v)-n$. Then $v\ge L-1$, $r\ge19$ and $L\ge32$. Use join $L$ and offsets
\[
 (a',w')=(4,0)\quad(J\ge11),\qquad
 (a',w')=(7,11)\quad(1\le J\le10).
\]
These follow from Lemma~\ref{lem:all391} or Lemma~\ref{lem:orders410}. The two gaps are $b'=L+w'-n-z$ and $t'=r-w'$. Indeed $L-n\ge J-1$, so $b'\ge6$, and $t'\ge8$. Update to $(S+n,t',a')$. For $J\ge11$ the output $r+4$ has cost at most $J-4$, preserving the invariant. Otherwise $r-4$ has cost at most $J+4\le14$, and we stop.

At every insertion $X=k+S$ after updating is at most $R-1$, including the initial insertion of $C$. Fill the gaps by the scan of Lemma~\ref{lem:cost399}. Its proof also applies for $k=6$ or $S=5$, since it uses only gaps of length at least six, $X<R$ and the middle path of length $R-7$. With no insertion use the original single placement. The induction now applies to any remaining parts. The optional initial word gives a shift of cost at most six by Theorem~\ref{thm:five405}. Apply the full-core reduction.
\end{proof}

The theorem allows arbitrary repetitions of a block of size at least 20 followed by either split of size five.

\subsection{Arbitrary runs of size five between large blocks}

Write $A=(1,2)$ and $B=(2,1)$ as before. Divide each run of these letters after a block of size at least 20 into an initial word of length zero through three and subsequent words of length four. A word of length four has size 20. Two possible costs require care because the available orders for such a word need not cover last offsets 1 and 17.

Call a shift $v$ admissible here if $v\le5$ or $g(v)\notin\{3,19\}$. A large part consists of a block of size $N\ge20$ followed by a word $W$ of length zero through three. A short part consists of four letters $A,B$ in any order. All words are in prepending order. Write $m=5|W|$ when placing a word.

\begin{lemma}[Finite orders for the parts]\label{lem:tables411}
The following orders exist in both signs.
\begin{enumerate}
\item Every part admits the offset pairs $(4,0),(4,2),(7,11)$.
\item Every short part admits an admissible first offset at most 15 for each last offset in $[0,18]\setminus\{1,17\}$. It also admits $(2,4),(0,8),(0,18)$.
\item For a large part with nonempty $W$, let $y=N-g(s)$ with $-m\le y\le37$. At last offset $y+m$ there is an admissible first offset at most 15. Include also $y=42$ for $m=5$ and $y=53,54,67,68,69$ for $m=15$.
\end{enumerate}
\end{lemma}
\begin{proof}
The files in \texttt{anc/binary411} use 1 and 2 for $A,B$. The four short-word tables give the letters, offsets and both permutations, using the displayed orders of Theorem~\ref{thm:five405} at length one. There are 574 distinct word and offset combinations. For a single large block use Lemmas~\ref{lem:all391} and~\ref{lem:two399}.

For a nonempty tail use the base sizes and pivot rule of Lemma~\ref{lem:orders410} with the same $y$. The two fields after $y,M,f$ give the two arm lengths for one letter, the two letter codes for two letters, or the first code and the remaining two codes as a decimal pair for three letters. The large block comes last in spine order. The extra tables give $(4,2)$ with $y=2-m$. Including the earlier one-letter table, \texttt{verify411.py} checks 122478 pairs. It checks all required keys and offsets, both permutations, the spine and arm steps, the alternating signs, and the marks on the last two arms with top index $M+m-1$. The insertions of Lemma~\ref{lem:small404} therefore extend the rows to every split at every required size.
\end{proof}

\begin{lemma}[Starting with a word]\label{lem:start411}
Suppose $y=N-g(s)\ge38$ and a word of size $m=5,10,15$ follows the large block. Exclude the additional values already covered for that word by Lemma~\ref{lem:tables411}. Write $R$ for the largest power of two at most $y$, $k=y-R$. We also allow $m=20$ when $k$ is inadmissible and $y-4$ is not an admissible shift of cost at most 20.

There is a spacing $H\in\{R,R/2\}$, $H\ge32$, and a listed word order $(a,w)$ with dyadic join $d$. Put
\[
 X=y-H+m,\qquad b=d+w-m,\qquad t=X-d-w,\qquad u=t+a .
\]
Here $t\ge6$ and $b$ is zero or at least six. Place the word at $[t,t+m-1]$ and the two branches at $X+p,X+H+p$. One of the following holds.
\begin{enumerate}
\item $X<H$, $u$ is admissible and either $g(u)\le20$ or $a\le4$ and $X+g(u)\le H$.
\item $X<H$, $g(u)=19$, $a\le4$ and $X+20<H$.
\item The two gaps can be filled immediately with output $u$ admissible of cost at most 20.
\end{enumerate}
\end{lemma}
\begin{proof}
We first describe two sufficient tests for immediate filling when $X\ge H$. Use the window argument of Lemma~\ref{lem:near410} for the gaps $[0,t-1]$ and $[t+m,X-1]$, omitting an empty second gap.
\begin{itemize}
\item Put $q=\max(2,X+1-H)$. Require $t\ge6+2q$ and $t+m\ge q+3$. Translate both gaps by $H$, trimming $q$ points at the left of the first window only.
\item Alternatively require $d=H$, $m-w\ge4$, $H-m-3\ge9+w$ and $H-t-m\ge4$. Process the second gap first with translation $H$ and window $[H+t+m,2H+t-4]$, then the first gap with translation $2H$ and no trimming.
\end{itemize}
In the first test the windows are disjoint and start above $X$. In the second the first window starts at $X+m-w$, with right trim $w+3$, and the left and right endpoints increase by at least four and by three respectively. Thus the width, cut and edge conditions in that lemma hold, including the middle path when the cut reaches $X+H$. The shortened size is $N-X+m=H+g(s)$. The joins are $d$ and $D(s)$.

For $38\le y<512$ the check in \texttt{arith.py} tries both spacings, all listed pairs for the word and powers $2\le d\le H$. It tests the displayed inequalities and in the immediate case checks admissibility and cost as well as one of the two window tests. The verifier finds a choice for every required input.

Now $R\ge512$. For $m=20$ take $H=R$. If $k=13$ take $(a,w,d)=(2,4,16)$. Otherwise put $T=D(k)$. If $T=R$, the hypothesis excludes $k=R-3$, so $k=R-19$. Take $(0,8,R/2)$, giving $X=R+1$ and $t=R/2-7$, and use the first window test. If $T<R$, take $(0,18,16)$. Then $t=k-14$ and $X<R$. For $k=T-3$ the output is $T-17$ with $T\ge32$, and for $k=T-19$ it is $T-33$ with $T\ge64$. These are admissible and $X+g(t)\le R$.

For $m\le15$ first handle $6\le k<40$, $k\ne10$. With $H=R$ the verifier finds a listed pair with $a\le4$ and a power $d\le64$ giving the gap bounds and an admissible $u$. These tests are independent of $R$, and $u\le43$ suffices for the first alternative.

For $40\le k\le R-m-24$ use $H=R$ and choose
\[
 d=\begin{cases}
 32& k\le R/2-40,\\
 R/4& R/2-40<k<R/2+40,\\
 R/2& k\ge R/2+40 .
 \end{cases}
\]
Every word has listed choices $a-w=\pm2$ with $a\le4$. Both gaps are at least six. The outputs $k+m-d\pm2$ differ by four and are at least eleven. They cannot both be inadmissible, since the excluded values above five are $13,29,45,61,\ldots$ of the forms $T-3,T-19$ with $T=D(u)$. In the first range use $g(u)\le u+2$ and in the second use $g(u)\le R/2-u$ to get $X+g(u)\le R$. In the third try the plus sign first. Its cost is at most $R-X-2$. If inadmissible, subtracting four increases the cost by at most four, giving at most $21\le R-X$.

The remaining tests are independent of scale. For $k=0,\ldots,5,10$ take $H=R/2$, and for $R-m-23\le k<R$ take $H=R$. In either case $x=X-H$ is fixed as $R$ doubles. The file \texttt{edge.py} checks at $R=512$ the gap bounds with $t=H+x-d-w$ and admissibility subject to the cost-19 alternative below. The choices are as follows.
\begin{itemize}
\item For $d=2,4,\ldots,64$ require $2\le H-u\le20$, allowing $b=0$ also when $x\ge0$ since the empty gap is omitted. The difference $H-u$ and $b$ are fixed, and when $x\ge0$ the first window test holds since $x\le25$ and $H\ge256$.
\item For $d=H/2$ require $x<0$, $a\le4$ and $2\le H/2-u\le\max(20,-x)$. The difference is fixed and equals the cost. At cost 19 allow the second alternative of the lemma if $x\le-21$.
\item For $d=H$ require $x\ge0$, $u\le15$ and the second window test. Here $t$ and $u$ are fixed.
\end{itemize}
All inequalities persist on doubling, and the finite tests succeed for every word.
\end{proof}

\begin{theorem}[Arbitrary runs and arbitrary large sizes]\label{thm:runs411}
From a continuation admitting shift zero, prepend any nonempty finite sequence of two-branch blocks of sizes in
\[
                       \{5\}\cup\{20,21,22,\ldots\}.
\]
Every positive split is allowed. The enlarged core admits a common shift with the continuation intact and its full binary completion has template complexity two. An initial word of sizes five through 19 is also allowed before the first large block.
\end{theorem}
\begin{proof}
Treat the maximal initial word below 20 by Theorem~\ref{thm:five405}. Its output costs at most six. After each large block put the remainder modulo four of the following run into its large part and divide the rest into short parts. Induct on the number of parts, assuming the input shift $s$ has cost at most the first size and is admissible if that part is short.

For a short first part take last offset $20-g(s)$. The only missing cases in Lemma~\ref{lem:tables411} would have costs 19 and 3. The former is excluded. In the latter $s=1,5$ and doubling the join gives last offset 13 or 9. Thus the output is admissible of cost at most 17.

For a large first part write $y=N-g(s)$. With a nonempty tail use Lemma~\ref{lem:tables411} where applicable and otherwise Lemma~\ref{lem:start411}. With no tail and $y\le37$ use the single placement of Theorem~\ref{thm:isolated410}, changing the first offset to $y-4$ if the proposed value is 13. For larger $y$ put $R,k$ as in Lemma~\ref{lem:start411}. Use first offset $k$ and last offset $y$, except that $k=R-1$ is replaced by $y-4$ of cost five. If $k$ is inadmissible it has cost at most 19, sufficient if the next part is large or absent. Before a short part use $y-4$ if admissible of cost at most 20, and otherwise include that short part by the $m=20$ case of Lemma~\ref{lem:start411}.

We spell out the remaining insertions. In the reserved construction let $X$ be the current position before adding $p$ of the first branch of the original large block, $H$ its spacing, $K$ the unassigned length at the far left, $z$ the first offset of the leftmost placement, and $v=K+z$. After the word placement $K=t,z=a$. For a single block requiring insertion take $H=R$, $K=X=k$, $z=0$. Ordinarily stop if the next part accepts the output or is absent. When continuing we have
\[
                     X+g(v)\le H,\qquad 0\le z\le4 .
\]
For the single block this follows from $k\le R-2$.

The second alternative in Lemma~\ref{lem:start411} requires a separate step only before a short part. Here $g(v)=19$, $D(v)=2L$ with $L\ge32$. Insert the short part at $(0,8)$ with join $L$, using gaps $L-12-z$ and $L-7$ on its right and left respectively. Both are at least six and the output $L-7$ is admissible of cost seven. The updated position $X+20$ is strictly below $H$ by hypothesis.

In the ordinary continuing case the next size $n$ satisfies $20\le n<g(v)$. Use $2L=D(v)$, $r=v+n-L\ge19$ and $J=L-r=g(v)-n$ as before. For $J\le10$ take $(a',w')=(7,11)$. Otherwise take $(4,0)$ if $r+4$ is admissible and $(4,2)$ if it is not. Lemma~\ref{lem:tables411} covers every part. With join $L$ the gaps $L+w'-n-z$ and $r-w'$ are at least six as in Theorem~\ref{thm:isolated410}. The new output is $r+a'-w'$. In the first case it lies between $L-14$ and $L-5$ and has cost $J+4$ since $L\ge32$. In the other cases it is admissible, since subtracting two from an excluded $r+4\ge23$ cannot give another excluded value. Its cost is at most $J-2$, preserving the invariant with $X$ increased by $n$ and $z=4$.

Every insertion leaves $X<H$. The scan of Lemma~\ref{lem:cost399} fills the gaps as in Theorem~\ref{thm:isolated410}. All inserted orders have balanced alternating signs and the original join remains $D(s)$. The next unprocessed part, if any, satisfies the induction hypotheses. Apply the full-core reduction.
\end{proof}

In particular the size 104 and every larger size can occur immediately before a run of either split of size five, with no bound on the length of the run. Arbitrary occurrences of sizes six through 19 between these runs are still outside this theorem.

\subsection{Reducing the minimum separating size to fifteen}

We retain the definition of admissibility from Theorem~\ref{thm:runs411}. A large part now begins with a block of size $N\ge15$ and has a tail of zero through three letters of size five. A short part still has four such letters. The two changes in the induction are a smaller stopping cost and an extra case when the joining power is 16.

\begin{lemma}[Orders and starts at cost fifteen]\label{lem:starts412}
Lemma~\ref{lem:tables411} holds for the enlarged collection of parts with first offset at most 14 in its second and third assertions. In the third assertion also allow $y=44,45$ for $m=5$ and $y=42,66,74$ for $m=15$. Every short part admits $(6,4)$.

For the remaining starts of Lemma~\ref{lem:start411}, replace the stopping cost 20 by 15, including the test on $y-4$ for $m=20$. Keep the exceptional cost 19 and the bound $X+20<H$ in its second alternative.
\end{lemma}
\begin{proof}
The verification files are in \texttt{anc/binary412}. The earlier tables already avoid first offset 15, as checked by \texttt{verify412.py}. The 43182 rows in \texttt{bases.txt} use the previous format with the number of letters prefixed. At $15\le N\le19$ they cover every split and every $-m\le y\le N-2$ directly. At the five additional combinations of $m,y$ they cover every base size from $y+2$ through $y+10$, marking the last two sizes for extension. The verifier checks all keys, both signed orders, the first offsets including the prescriptions at last offsets $0,2,11$, and the marks as in Lemma~\ref{lem:tables411}. The same pivot construction applies. Single blocks still admit all three insertion pairs by Lemmas~\ref{lem:all391} and~\ref{lem:two399}. The 16 rows in \texttt{pair.txt} check $(6,4)$ for the short parts.

For $m=20$, $k=13$, take $(H,a,w,d)=(R,6,4,16)$. Then $b=0$, $t=13$, $u=19$ has cost 13, and $X=33$. For $R=32$ the first window test holds with $q=2$. Otherwise $X<R$.

For $38\le y<512$ the verifier checks all other required starts by the same finite loops as in Lemma~\ref{lem:start411}, with the two new stopping tests in \texttt{choices412.py}. For $R\ge512$ the remaining $m=20$ choices there either have cost seven or satisfy $X+g(u)\le R$. For $m\le15$ the interior choices also satisfy this last inequality. In particular the upper range with the minus sign has cost at most $21\le R-X$. For the scale-independent boundary cases \texttt{edge412.py} checks the three tests at $R=512$ with $2\le H-u\le15$ for fixed $d$, upper bound $\max(15,-x)$ for $H/2-u$ when $d=H/2$, and the additional requirement $g(u)\le15$ for $d=H$. Here again $t=H+x-d-w$, an empty second gap is omitted and the exceptional cost 19 is permitted for $d=H/2$ when $x\le-21$. The same differences and inequalities persist on doubling. No change to the window construction is needed.
\end{proof}

\begin{theorem}[Arbitrary runs with separating sizes at least fifteen]\label{thm:runs412}
From a continuation admitting shift zero, prepend any nonempty finite sequence of two-branch blocks with sizes in
\[
                       \{5\}\cup\{15,16,17,\ldots\}.
\]
Every positive split is allowed. The enlarged core admits a common shift with the continuation intact and its full binary completion has template complexity two. An initial word of sizes five through 19 is also permitted.
\end{theorem}
\begin{proof}
Treat the optional initial word and any leading letters of size five by Theorem~\ref{thm:five405}. Use the division into parts and induction hypotheses of Theorem~\ref{thm:runs411}. A short first part or a directly tabulated large part now has admissible output at most 14, hence cost at most nine. For a single first block with $y\le37$ replace either proposed offset 13 or 15 by $y-4$. These two cases have $y=29,31$ respectively. Other starts use Lemma~\ref{lem:starts412} or the single placement with $k=y-R$ as before, replacing $k=R-1$ by $y-4$.

An inadmissible $k$ before a short part is handled by the revised test on $y-4$ or by including that part with $m=20$. Before a large part it suffices to stop if the part accepts the cost. Otherwise retain $k$ and continue with $X=k$, $H=R$, $z=0$. Similarly, in the exceptional cost-19 alternative, use the previous repair before a short part. If a large part has size below 19, the bound $X+20<H$ implies the ordinary invariant $X+g(v)\le H$, so it can be inserted.

It remains to check the ordinary insertions for $15\le n<g(v)$, $0\le z\le4$. As before set $2L=D(v)$, $r=v+n-L$, $J=L-r$. Then $L\ge16$, $r\ge14$. For $L\ge32$ use the previous offsets. When $J\le10$ we have $r\ge22$, so the left gap $r-11$ is at least eleven and the output cost $J+4$ is at most 14. When $J\ge11$ the right gap is at least $J-1-z\ge6$, and the left gap at least $r-2\ge12$. If $r+4$ is inadmissible it is at least 29, so $r+2$ is admissible. The cost is at most $J-2$ as before.

For $L=16$ only $(v,n)=(15,15),(15,16),(16,15)$ occur. In particular the inserted part is a single block. Use join 16 and the following offsets:
\[
\begin{array}{c|c}
 (v,z,n)&(a',w')\\\hline
 (15,4,15)&(1,3)\\
 (15,4,16)&(0,4)\\
 (15,3,16),\ (16,4,15)&(1,9)\\
 \text{all other cases}&(0,8)
\end{array}
\]
The first row uses interior spacing two. In the first two rows the right gap $16+w'-n-z$ is zero. In the other rows it is at least six. The left gap $r-w'$ is always at least six and the output $r-w'+a'$ belongs to $\{6,7,11,12\}$. Thus the output is admissible of cost at most nine. Every insertion still leaves $X<H$ after updating, so the same gap filling and induction complete the proof.
\end{proof}

The new sizes 15 through 19 may occur anywhere, including between two size-five blocks.

\subsection{A mixed placement and the threshold ten}

We allow the first block of a large part to have any size $N\ge10$. As before the tail consists of zero through three letters of size five, and a short part contains four such letters. Keep the admissibility condition of Lemma~\ref{lem:start411}. We will use stopping cost ten. During a continuing insertion we additionally exclude the state
\[
                              (v,z)=(15,4).
\]
Here $v$ is the tentative output and $z$ is its offset within the leftmost placement.

\begin{lemma}[Placements down to size ten]\label{lem:placements413}
The direct placements of Lemma~\ref{lem:starts412} extend to $10\le N\le14$ with a nonempty tail. For the direct starts also include the following values of $y=N-g(s)$:
\[
\begin{array}{c|l}
m& y\\ \hline
5&46,47,48,49,58,60,61,62,74\\
10&69\\
15&64
\end{array}
\]
Every short part admits $(10,4)$. Every part admits $(4,0),(4,2),(6,4)$, and every part of total size at least 13 admits $(7,11)$. For a large part of total size 15 or 16 with a nonempty tail one may also use $(0,8),(1,9)$.
\end{lemma}
\begin{proof}
For single blocks these are the usual spacings, including interior spacing two. For short parts use the earlier tables and the 16 pairs in \texttt{anc/binary413/pair.txt}. For large parts with tails the 33872 rows in \texttt{bases.txt} in the same directory have the format of Lemma~\ref{lem:starts412}. They include every split at sizes ten through fourteen for $-m\le y\le N-2$, with prescribed pairs at last offsets $0,2,11$. For the additional displayed values use bases $y+2$ through $y+10$ with the last two marked. For $(6,4)$ use sizes ten through 21 with the last two marked. The last assertion needs only sizes ten and eleven with one letter. The verifier checks these keys, both permutations, alternating signs, all dyadic steps, offsets and marks, and the earlier pivot argument extends the marked rows. The new direct starts have first offset at most twelve and admissible.
\end{proof}

\begin{lemma}[The five exceptional positions]\label{lem:mixed413}
Suppose the tail is $A=(1,2)$ and $y=2H+e$, where $H\ge64$ is dyadic and
\[
                        e\in\{-6,-4,-3,-2,10\}.
\]
If the next part has size below 15, it can be included in the start, with either immediate admissible output of cost at most ten or the ordinary continuing invariant of Theorem~\ref{thm:runs411}, avoiding $(15,4)$. Otherwise the original part alone has admissible output of cost at most fifteen.
\end{lemma}
\begin{proof}
In the latter case take spacing $H$ and the following $(a,w,d)$ for $A$, in the notation of Lemma~\ref{lem:start411}:
\[
\begin{array}{c|ccc}
 e& a&w&d\\\hline
 -6,-4,-3&3&1&16\\
 -2&0&2&16\\
 10&3&1&32
\end{array}
\]
The costs in order are $15,13,12,15,15$. At $e=-6$ use the ordinary scan with $X=H-1$ and stop. In the other cases the first window test applies, since $X-H=e+5$ and $t=X-d-w$.

Now the next part of size $n<15$ is a single block. Replace the word by $A$ followed by this block and put $m=5+n$. The 2210 pairs in \texttt{mixed.txt} give $n$, the first arm length of this block, the two offsets and the two orders. The four arm lengths in spine order are $f,n-2-f,1,2$. The checks are as in Lemma~\ref{lem:placements413}.

For $e<0$ take spacing $H$ and test the two windows of Lemma~\ref{lem:start411} at $H=64$. For every split the verifier finds either the first test with $d=16,32$ or the second with $d=H$, in each case with admissible output of cost at most ten. With fixed $d$ the difference $H-u=d+w-a-e-m$ stays fixed and equals the cost, while $t$ increases with $H$ and the trim is fixed. For $d=H$ the output and $t$ stay fixed. Thus the same orders work at every larger power. For $e=10$ use spacing $2H$ and choose $d+w=m$, $a\le4$, with $10+a$ admissible. The same finite check supplies these pairs. Then $b=0$, $t=10$, $X=10+m\le29$, so $X+g(10+a)\le 2H$. This proves the claim.
\end{proof}

\begin{theorem}[Arbitrary runs with separating sizes at least ten]\label{thm:runs413}
From a continuation admitting shift zero, prepend any nonempty finite sequence of two-branch blocks of sizes in
\[
                         \{5\}\cup\{10,11,12,\ldots\}.
\]
All positive splits are allowed. The enlarged core admits a common shift with the continuation intact and its full binary completion has template complexity two. An initial word of sizes five through 19 is also permitted.
\end{theorem}
\begin{proof}
Use the initial word, partition into parts and induction of Theorem~\ref{thm:runs412}. The direct short and large starts there cost at most nine. In the single-block case with $y\le37$ the replacement at $y=29,31$ still applies. For larger single blocks test the actual next size before stopping, and use the bound ten in the alternative test on $y-4$ before a short part.

We give the details for the remaining starts. Use Lemmas~\ref{lem:placements413} and~\ref{lem:mixed413} wherever applicable. Elsewhere use Lemma~\ref{lem:start411} with stopping bound ten, retaining its exceptional cost-19 alternative and excluding $(u,a)=(15,4)$ in continuing states. For $m=20,k=13$ take $(H,a,w,d)=(R,10,4,16)$, giving $u=23$ of cost nine and the same gaps as in Lemma~\ref{lem:starts412}. The remaining cases below $y=512$ are verified by \texttt{choices413.py} and \texttt{verify413.py} in \texttt{anc/binary413} using the stated tests.

For $R\ge512$ the other $m=20$ choices have cost seven or satisfy the continuing bound with $a=0$. For $m\le15$ and $6\le k<40$, use the previous finite test with $H=R$, excluding $(15,4)$. At $k=10$ use the boundary test instead, except for the single letter $B=(2,1)$ where $(a,w,d)=(1,3,2)$ gives $t=10$ and $u=11$. The single letter $A$ at that value is covered by Lemma~\ref{lem:mixed413}. In the interior range $40\le k\le R-m-24$ the old inequalities give $X+g(u)\le R$. If $u=15$ in this range then $d=32$ and $m=5$, so $a\le3$. For the remaining boundary tests \texttt{edge413.py} uses $t=H+x-d-w$ and the same three scale-independent tests as in Lemma~\ref{lem:starts412} with stopping cost ten. The four excluded upper boundary values for $A$ are precisely the negative $e$ of Lemma~\ref{lem:mixed413}. For $d=H/2$ the exceptional cost 19 remains available when $x\le-21$. The inequalities persist on doubling. This establishes the starts.

Use the former cost-19 repair before a short part and ordinary insertion before a large part of size below the cost. As before write $2L=D(v)$, $r=v+n-L$, $J=L-r=g(v)-n$ for the incoming state and inserted size $10\le n<g(v)$. For $L\ge32$ use join $L$ and take the first applicable row:
\[
\begin{array}{l|c}
\text{condition}&(a',w')\\\hline
 J\le6,\ n<13 &(0,4)\\
 J\le6 &(7,11)\\
 7\le J\le10 &(6,4)\\
 r=11 &(1,3)\\
 r+4\text{ inadmissible} &(4,2)\\
 \text{otherwise}&(4,0)
\end{array}
\]
Indeed $r\ge9$, and $r=11$ implies $n\le12$, so that row uses a single block. The gaps $L+w'-n-z$ and $r-w'$ are at least six by $L-n\ge J-1$ and $z\le4$, using $n\le12$ in the first and fourth rows. The first two rows give cost $J+4$, the third gives $J-2$, and the fourth gives output nine. All stop with admissible output of cost at most ten. In the last two rows the output is admissible and costs at most $J-2$ since it is at most $L-2$. The fourth row has removed the only possibility of creating $(15,4)$ by adding four. Adding two could give 15 only at $r=13$, where $r+4=17$ is admissible.

Finally $L=16$ leaves $15\le v\le21$ and $10\le n<32-v$. For $n=15,16$ use the table of Theorem~\ref{thm:runs412}. Since $(15,4)$ is excluded, the only pairs needed for a nonsingle part are $(0,8),(1,9)$. For $n\le14$ the part is single. For each $z=0,\ldots,4$ with $(v,z)\ne(15,4)$ the verifier tries all offsets in $[0,n-2]$ at dyadic spacing at least four or interior spacing two and joins $d=2,4,8,16$. It finds $b=d+w'-n-z$ zero or at least six, $t=v-z-b\ge6$ and admissible output $t+a'$ of cost at most ten. Smaller $L$ cannot occur. The continuing invariant and gap filling of Theorem~\ref{thm:runs411} now give the induction and the full-core conclusion.
\end{proof}

Thus only sizes six through nine remain to be incorporated in arbitrary positions in the unrestricted statement.

\subsection{The unrestricted two-branch block theorem}

The key is to partition a run of small blocks from its far end. We can then attach any unfinished word to the preceding large block. This allows the four sizes six through nine to occur anywhere, including the split $(2,2)$ at six.

A small letter is any positive split of size five through nine. There are twenty letters. Continue to write words in prepending order. For this subsection call $v$ safe if
\[
 v\le5\quad\text{or}\quad g(v)\notin\{3,19,20,21\}.
\]
Recall that $D(v)=v+g(v)$ is the least power of two at least $v+2$. An order pair $(a,w)$ always means orders in both signs, with first and last branch positions $a+p,w+p$ in sign $p$.

\begin{lemma}[Partition from the right]\label{lem:parts414}
Every run of small letters factors as a possibly empty tail followed by a sequence of short parts. There are 93 possible nonempty tails, of size at most 18. The short parts have the following properties, with $n$ their total size.
\begin{enumerate}
\item An ordinary part has two or three letters and $11\le n\le22$. Each $0\le w\le n-2$ admits $a\le6$. The differences $a-w=2,4$ occur with $a\le4$, and $-4$ occurs. For $n\le12$ there is also a difference $-2$ with $w\le5$.
\item A four-letter part has $20\le n\le27$. Each $0\le w\le n-2$ admits safe $a\le14$, allowing exceptions $w=1,n-3$ only for $n\le22$. Call these parts of size 20 through 22 restricted. Every four-letter part admits
\[
 (4,0),\ (4,2),\ (6,4),\ (7,11).
\]
Restricted parts also admit $(0,8),(0,14),(10,4)$.
\item For an ordinary part, $15\le v<32-n$, $0\le z\le4$, $(v,z)\ne(15,4)$, there are offsets and $d\in\{2,4,8,16\}$ such that
\[
 b=d+w-n-z\in\{0\}\cup[6,\infty),\quad t=v-z-b\ge6,
 \qquad t+a\text{ safe},\quad g(t+a)\le10.
\]
\end{enumerate}
\end{lemma}
\begin{proof}
Use the files in \texttt{anc/binary414}. Start with the last letter and extend to the left until the word passes the tests in \texttt{parts.py}. For two and three letters test the ordinary conditions including the last assertion, leaving the additional difference $-2$ for a subsequent check. At four letters test the second assertion up to the extra restricted pairs. Each success removes that suffix and restarts the procedure. The complete counts are
\[
\begin{array}{c|rrr}
\text{length}&\text{tested}&\text{removed as a part}&\text{left for extension}\\\hline
1&20&0&20\\
2&400&369&31\\
3&620&578&42\\
4&840&840&0
\end{array}
\]
Each new row tests every possible letter before every word left in the previous row. Thus exhaustion of the run before a success leaves one of the $20+31+42$ tails or the empty word. No assertion of impossibility is needed for words left for extension.

The 81905 rows of \texttt{parts.txt} give the letter count, ordered splits, offsets and two permutations. The checker reverses the order of letters for spine order, retaining the order of each split. It checks the permutations, branch positions, dyadic steps on the spine and rooted arms, and alternation of branches and terminals in increasing order with the prescribed sign. The files \texttt{base.py} and \texttt{arithmetic.py} check the partition and the extra assertions. For single letters we use the orders of Theorem~\ref{thm:five405}.
\end{proof}

A large part consists of a block of size $N\ge10$ and a possibly empty tail. For input $s$ write $y=N-g(s)$ and let $m$ be the tail size. We first describe how to begin such a part with a nonempty tail.

\begin{lemma}[Starts and insertion orders]\label{lem:start414}
Every large part with nonempty tail admits $(4,0),(4,2),(6,4),(7,11)$, and also $(0,8),(1,9)$ if its size is at most 16. Suppose $y\ge-m$. Apart from the five positions of Lemma~\ref{lem:mixed413} for the singleton $A$, there is either a direct safe output of cost at most ten or the following construction.

Use the notation $R,k,H,X,b,t,u,a,w,d$ of Lemma~\ref{lem:start411}, with $y\ge38$, $y-H\ge6$, $t\ge6$ and $b$ zero or at least six. We obtain one of the following.
\begin{enumerate}
\item A safe output of cost at most ten, with $X<H$ or one of the two immediate window tests of that lemma.
\item $X+g(u)\le H$ with safe $u$.
\item $g(u)\in\{19,20,21\}$ and $X+g(u)+1<H$.
\end{enumerate}
In the last two alternatives require $(u,a)\ne(15,4)$ and
\[
 a\le4\quad\text{or}\quad
 (a=5,\ u\ge40,\ u+1\text{ is not a power of two}).
\]
\end{lemma}
\begin{proof}
For $38\le y<512$, \texttt{c2.py} tries $H=R,R/2$ with $H\ge32$, all listed pairs and dyadic $2\le d\le H$, testing the stated conditions. Outside the five positions, all failures have $y\le74$.

For these failures and $-m\le y<38$ put $B=\max(20,y+9)$. Test every $M$ from $\max(10,y+2)$ through $B+1$. First try single-block offsets $(v,y)$ at spacing a power of two at least four or interior spacing two, and tail offsets $(a,w)$ with $m+v-w$ dyadic and $a$ safe of cost at most ten. These spacings persist on increasing $M$. Otherwise use a joint order with last offset $m+y$. For the prescribed insertion orders use $y=w-m$ and sizes ten through 21, truncating at $16-m$ for the last two orders.

The three compressed tables \texttt{direct1.gz} through \texttt{direct3.gz} contain 255959 pairs. The fields are tail index in the enumeration of \texttt{base.py}, $y,M$, first arm length, prescribed first offset (or $-1$ for a free start), actual first offset, mark code and both permutations. The program \texttt{verify414.py} checks every required key and split, the orders as above, the free output condition and the marks at $M=B,B+1$ with top index $M+m-1$. For larger sizes use the base of matching parity and the pivot argument of Lemma~\ref{lem:orders410}. This proves the finite claims.

For $R\ge512$ first take $k<40$ or $k\ge R-m-23$. The test in \texttt{edge.py} at $R=512$ covers every such position except the stated exceptions. For small $k$ it first tries $H=R$, fixed $d\le64$, $a\le4$. Here $u\le43$ and $X\le57$ are fixed. Otherwise use $H=R/2$ for small $k$ and $H=R$ at the upper end. Now $x=X-H$ is fixed on doubling. For fixed $d\le64$ the test requires $2\le H-u\le10$. For $d=H/2$ it requires $2\le H/2-u\le\max(10,-x)$. These differences equal the cost and remain fixed. In both cases $t$ increases, as does $b$ if it varies, and any first window trim stays fixed. For $d=H$ use the second window with fixed $t,u$ and increasing $b$. Thus all successful tests persist.

In the remaining interval $40\le k\le R-m-24$ use $H=R$ and the three choices of $d$ in the interior range of Lemma~\ref{lem:start411}. Put $P=k+m-d$. Every tail admits differences $\pm2$ with $a\le4$ except the word $((3,1),(1,2),(2,2))$ of size 17, which has $(5,3),(0,2),(0,6)$. Try $P+2$ then $P-2$. Both gaps are at least six. Unsafe values above five are $13,29$ and the numbers $T-c$ for powers $T\ge64$ and $c=3,19,20,21$. No two differ by four. For the exceptional word, if $P+2<40$ use $P-2,P-6$ instead. If $P+3$ is dyadic and $P+2\ge40$, then $P-2$ has cost five.

In the first range $d=32$ use $g(u)\le u+2$ and $X\le R/2-22$. In the second $d=R/4$ use $u\le R/2-2$ and $g(u)\le R/2-u$. These give $X+g(u)\le R$. Output 15 from the plus choice requires $k=40,m=5$, with $a\le3$. A minus choice giving 15 would have been preceded by a safe plus choice of 19, and for the exceptional word even $P-6\ge19$. In the last range $d=R/2$ the plus choice costs at most $R-X-2$. If unsafe, decreasing by four gives cost at most 25, sufficient unless $R-X=24$, when the plus choice already has cost 22 and is safe. This proves the lemma.
\end{proof}

\begin{theorem}[Unrestricted two-branch blocks]\label{thm:runs414}
From a continuation admitting shift zero, prepend any nonempty finite sequence of two-branch blocks of sizes at least five. Every positive arm split is allowed, in arbitrary order. The resulting core admits a common shift with the continuation intact, and its full binary completion has template complexity two.
\end{theorem}
\begin{proof}
Use Theorem~\ref{thm:five405} on the initial small run, obtaining a shift at most six. After each block of size at least ten apply Lemma~\ref{lem:parts414} to the following small run, attaching the tail to that block. Induct on the resulting parts. A part of size $n$ accepts an input $s$ if $g(s)\le n$, subject only to the following exclusion for restricted parts:
\[
 s>5,\qquad g(s)\in\{3,n-1\}.
\]
Every safe shift of cost at most ten is accepted by every part.

\paragraph{Starting a part.}
For a short part use $w=n-g(s)$. At a restricted part the only possible missing offset is now $n-3$ with $s=1,5$. Doubling the join gives $w=n-s-6$, which is available. The first offset is safe of cost at most ten.

For a large part with nonempty tail apply Lemma~\ref{lem:start414}. At the five exceptional positions use Lemma~\ref{lem:mixed413} if the next size is at least 15 or absent. Its costs $15,13,12,15,15$ are safe. For a smaller next part include it in the word after $A$. It is a single block or an ordinary pair. The latter case uses \texttt{extra.txt}, giving the two ordered splits, offsets and both permutations, with $A$ last in spine order. The verifier checks the 6616 new pairs and 2210 previous pairs. At $H=64$ in that lemma the same tests succeed for each next part, with safe outputs for the immediate windows. The same scaling proof applies. For $e=10$ the output $10+a$ is safe, $a\le4$ and $X+g(10+a)\le2H$.

For a single block use last offset $y=N-g(s)$. For $y\le37$ take $y+4$ if $y<4$ and otherwise subtract the largest power of two at most $y$, replacing a result 13 or 15 by $y-4$. This gives a safe output of cost at most nine. For $y\ge38$ use $R,k$ as above and output $k$, replacing $k=R-1$ by $y-4$ of cost five. If accepted or at the end, stop. If the next size is smaller than $g(k)$, reserve the single block with $X=k,H=R,z=0,v=k$ as in Theorem~\ref{thm:runs411}.

Otherwise the next part is restricted, of size $m=20,21,22$, and $g(k)=3$ or $m-1$. Use $y-4$ if safe of cost at most ten. At $k=13$ and $m\ge21$ use the original $k$ and immediately place the next part by doubling its join, giving last offset $m-19$. In all remaining cases include this part as the word in Lemma~\ref{lem:start414}. For $k=13,m=20$ take $(H,a,w,d)=(R,10,4,16)$, giving $u=23$, using the first window if $R=32$. Below $y=512$ the remaining choices are checked by \texttt{arithmetic.py}. For $R\ge512$ put $T=D(k)$ and $H=R$. If $T=R$ then $k=R-(m-1)$ since $R-3$ was handled by $y-4$. Use $(0,8,R/2)$, with $X=R+1,t=R/2-7$ and the first window. If $T<R$ use $(0,14,16)$. Then $b=30-m$ and $u=t$ is $T-(33-m)$ for cost three, or $T-29$ for cost $m-1$. Respectively $T\ge32$ or $T\ge64$. Both give safe outputs and $X+g(u)\le R$.

\paragraph{Continuing a placement.}
Use the reserved construction of Theorem~\ref{thm:runs411}. The left gap is $v-z$, the current first offset is $z$, and $X$ increases by each inserted size. Unless stopping, maintain
\[
 X+g(v)\le H,\quad (v,z)\ne(15,4),\quad
 z\le4\ \text{or}\ (z=5,\ v\ge40,\ v+1\text{ not dyadic}).
\]
For a rejection by a restricted part of size $n=g(v)+1$ require also $X+n<H$. This follows from the third alternative of Lemma~\ref{lem:start414} or the insertion estimate below. Rejection at cost three was already handled for the single start and cannot arise from the other continuing choices.

Write $2L=D(v)$. In the restricted rejection just described, $L\ge32$. Insert $(0,8)$ with join $L$. The gaps $L+8-n-z$ and $L-7$ are at least six, and the output has cost seven. Otherwise $10\le n<g(v)$. Set
\[
 J=g(v)-n,\qquad r=L-J=v+n-L\ge n-1.
\]
For $L=16$ use the last test of Lemma~\ref{lem:parts414}. For single blocks the same test succeeds with the ordinary single spacings, and for large parts with tails of total size 15 or 16 it succeeds with $(0,8),(1,9)$, as checked in \texttt{arithmetic.py}. Here $15\le v\le21$, $z\le4$. Smaller $L$ cannot occur.

For $L\ge32$ use join $L$. The right and left gaps and new output are
\[
 L+w-n-z,\qquad r-w,\qquad r+a-w.
\]
Use the following rows in order, replacing the indicated pair for an ordinary part by the same difference from Lemma~\ref{lem:parts414}.
\[
\begin{array}{l|c}
J\le6, n\le12 &(0,4)\\
J\le6 &(7,11)\\
J\le10 &(6,4)\\
r=11 &(1,3)\\
r+4\text{ unsafe} &(4,2)\\
\text{otherwise} &(4,0)
\end{array}
\]
For ordinary parts use $a\le4$ for positive differences and $w\le5$ at $r=11$. For single blocks use the usual spacings. Both gaps are at least six. Indeed $L-n\ge J-1$, improved to $J$ when $z=5$. In the first two rows $r\ge26$, with $w\le20$ for ordinary parts and $L-n\ge10$ for those parts. In the third row $r\ge22$, and for ordinary parts $L-n-z\ge6$ since $z\le4$ at $L=32$. The fourth row has $n\le12$. In the last two rows $w\le2$ and $r\ge9$.

The first three rows give safe costs $J+4$ or $J-2$, at most ten. The fourth gives output nine. In the last two rows the cost is at most $J-2$ since the output is at most $L-2$. Adding four cannot produce $(15,4)$ after removal of $r=11$, and at $r=13$ the plus-four choice is safe. When $r+4$ is unsafe, $r+2$ is safe except possibly when its cost is 21, arising from cost 19. In that case $J\ge23$, so $X+n+22<H$ by the incoming bound. This supplies the extra inequality for a possible restricted rejection and proves the induction on insertions.

All insertions leave $X<H$. Fill the reserved gaps by Lemma~\ref{lem:cost399} with the extension to gap total six or inserted size five explained in Theorem~\ref{thm:isolated410}. For immediate windows use Lemma~\ref{lem:start411}. The join to the old continuation and both alternating orders are preserved. Each stage consumes at least one part and leaves an accepted input for the next stage if present. The full-core reduction proves the conclusion.
\end{proof}

\subsection{A sharp obstruction at size four and a change of input shift}

Write $U=(1,1)$ and $B=(2,1)$ in prepending notation. Thus $BU^r$ has $2r+2$ adjacent branches, all with unit arms except the penultimate branch in root-to-continuation order, whose arm has length two. We study placements on the initial interval with the continuation translated intact, including its special leaf in the negative order. A specified input shift $s$ puts the continuation root at $n+s+p$ in sign $p$, where $n=4r+5$.

\begin{theorem}[Exact zero-input criterion]\label{thm:zero415}
For $r\ge0$ the following are equivalent for $BU^r$ at input shift zero.
\begin{enumerate}
\item A negative placement exists on the initial interval.
\item Both placements exist with a common output shift.
\item $r+1$ has at most two ones in binary.
\end{enumerate}
\end{theorem}
\begin{proof}
Let $h$ be the index of the branch meeting the continuation in the negative placement. A terminal must follow the last branch in increasing index order. Hence $h\le n-2$, and the dyadic join $n-h$ is even. Thus $h$ is odd. Two branches cannot occupy consecutive indices since their charges are equal. Every spine step between branches is therefore even, so all branches are odd. There are exactly $(n-1)/2$ of them, filling all odd positions. Position zero must be the unique neutral vertex since the first nonzero charge is negative.

The branch with the longer arm is adjacent to zero and has odd index, necessarily one. It is next to the branch at $h$ on the spine. Consequently
\[
                4(r+1)=n-1=(h-1)+(n-h)
\]
is a sum of two powers of two. This proves necessity.

Conversely write $n-1=P+Q$ with $2\le P\le Q$ powers of two, splitting a single power equally if necessary. In sign $p$ put the longer-arm branch at $1+p$ and its arm at $0,2-p$ in path order. For $1\le j\le 2r+1$ put a unit branch and its terminal at
\[
                   2j+1+p,\qquad 2j+2-p.
\]
Use $j=P/2$ as the branch meeting the continuation. Its join is $Q$ and the preceding spine step is $P$. If $r=0$ the longer-arm branch is the root. Otherwise traverse the remaining indices $[1,2r+1]\setminus\{P/2\}$ in a dyadic path ending at 1 if $P/2\ne1$, and at 2 otherwise. To see this directly, for $q=P/2>1$ descend from $2r+1$ to 1 skipping $q$, with a jump of two across the omission. For $q=1$ descend to 2. The final index is dyadic, so it joins the longer-arm branch. The two signs use the same spine permutation and the root indices differ by one. The displayed pairs give the required alternation and all arm edges are dyadic. This proves sufficiency, and the second assertion implies the first.
\end{proof}

For example $r=5$ gives $24=8+16$, whereas $r=6$ gives $28=16+8+4$. The latter is the first failure. This concerns a prescribed interface only. The next construction reverses the location of the neutral vertex.

\begin{theorem}[Restoring shift zero]\label{thm:reset415}
For every $r\ge1$, a continuation admitting shift one or shift three admits both placements after prepending $BU^r$. In both cases the output can always be zero.
\end{theorem}
\begin{proof}
Put the longer-arm branch at $e=n-3+p$ and its arm at $n-1,n-2-p$. These last three positions have the required charges in either sign. The remaining positions form unit pairs
\[
                  (2j+p,2j+1-p),\qquad 0\le j\le 2r,
\]
with the branch first in each ordered pair. Set $d=4$ for $s=1$ and $d=2$ for $s=3$. Take the branch at $e-d$ next to the continuation. The join is $s+3+d=8$.

Write $q=2r+1-d/2$ for its pair index. For $d=2$ traverse $0,1,\ldots,2r-1$ before reaching $e$, giving a jump of four to $e$. For $d=4$ traverse the interval $[0,2r-2]$ in increasing order and append $2r$, giving a jump of two to $e$. For $r=1$ this last list is $0,2$. Each list omits just $q$ and has dyadic steps after scaling by two. Finish with $e,e-d$ and the join. This verifies both orders and the stated root positions.
\end{proof}

\begin{corollary}[Arbitrary repetitions with a preceding size five]\label{cor:repeat415}
Starting with shift zero, one may concatenate in prepending order any finite number of words
\[
                A B U^r\quad(r\ge1),\qquad B B U^r\quad(r\ge1),
                \qquad A=(1,2).
\]
The result again admits shift zero. Any sequence from Theorem~\ref{thm:runs414} may then follow. For a nonempty construction the full binary completion has template complexity two.
\end{corollary}
\begin{proof}
At shift zero the size-five orders $(a,w)=(3,1)$ for $A$ and $(1,3)$ for $B$ give shifts three and one respectively. Apply Theorem~\ref{thm:reset415} after each such letter, and then the full-core reduction.
\end{proof}

\subsection{Two long arms separated by unit arms}

Read individual arms in prepending order. Write $X$ for a branch with a unit arm and $Y$ for one with an arm of length two. Thus $A=YX$, $B=XY$ and $U=XX$. In this notation a pair of successive occurrences of $Y$ gives the word $YX^kY$. The following criterion concerns an output prescribed to be zero, a stronger requirement than the existence of some common output.

\begin{theorem}[Exact return to zero for two long arms]\label{thm:return416}
At input shift zero, the word $YX^kY$, $k\ge0$, has both signed placements returning to shift zero with the continuation translated intact if and only if $k+2$ has at most two ones in binary. The positive placement alone forces this condition.
\end{theorem}
\begin{proof}
Put $m=k+2$ and $n=2m+2$. There are $m$ spine vertices and two neutral vertices. In a positive placement the root has index 1. Consecutive spine vertices cannot have index difference one, by alternation. Thus all branches have odd indices, omitting just one odd index $H$ in $[1,n-1]$. Before the first branch there must be a terminal, and each gap between branches contains exactly one terminal. No terminal follows the last branch. If $H$ is neutral, the other neutral is $E=H\pm1$. Indeed the exceptional gap has three positions, and if its middle position were a terminal then both neutrals would be even. In that case each of the two long-arm branches would have to be adjacent in index to one of those even neutrals. We examine this possibility first.

Write $h+1$ for the last spine index, with join $n-h$. If $H$ is a terminal, the neutrals are $H-1,H+1$. Since the root is at 1 it must use 2, whence $H=3$. The other long-arm branch must be at 5, giving $h=4$. If $H$ is the last position it cannot be a terminal, and both positions after the final branch are neutral.

Suppose now that $H$ is neutral. If the root uses $E$, then $E=2,H=3$ and $h-2$ is dyadic. Otherwise write $H=1+P$ with $P$ dyadic. The other long-arm branch uses $E$, hence $h=P\pm2$. We exclude $h=P-2$. Here $P\ge4$, $E=P$ and the branch at $P-1$ uses $P$. The terminal zero can only be reached from $P$, since all unit branches have odd index greater than one and $H$ is odd and greater than one. The terminal reached from $H$ must be even, so must be $P+2$ since $P$ is occupied. But the even position $P-2$ is then a terminal accessible only from a unit branch at $P-3$ or $P-1$. The latter is a long-arm branch. For $P\ge8$ the unit branches at $3,5,\ldots,P-3$ are forced successively to supply $2,4,\ldots,P-4$ since the root already uses $H$. For $P=4$ the position $P-3$ is the root itself. This is impossible. Thus in all cases $h-2$ is a power of two and
\[
                    2m=(h-2)+(n-h).
\]
Both summands are even, proving necessity.

For the converse write $m=q+b$ for powers of two $q\le b$, splitting a single power equally. We will also use the construction below at an even input $s$ when $m+s/2=q+b$, provided $q\ge2$ and $m\ge q+3$. Take $h=2q+2$. The join $n+s-h=2b$ is dyadic.

In the negative order use branch indices $2j$ for $0\le j\le m$, omitting $j=q$. Give the root the arm $(2q,2q-1)$ and the branch at $h$ the arm $(2q+1,2q+3)$. For unit branches below $2q$ use the preceding index as terminal and for those above $h$ use the following one. In the positive order use indices $2j+1$ omitting $j=1$. Give the root arm $(2,0)$ and the branch at $h+1$ arm $(3,4)$. Unit branches below $h+1$ take the following index and those above it the preceding one. These assignments exhaust the positions with the prescribed alternation. All arm differences are dyadic, including $h+1-3=2q$.

It remains to order the indices $j$ from zero to $q+1$. For $q\ge2$ and $m\ge q+3$ the negative path starts with $0,1,\ldots,q-1$, jumps to $q+3$, then traverses $[q+1,m]$ ending at $q+1$. The positive path starts at zero, jumps to 2, then traverses $[2,m]$ ending at $q+1$. Both interval traversals exist by Lemma~\ref{lem:complete-dyadic-endpoints}, since a prescribed endpoint is extreme. For $q=1$ both paths omit 1. Use $0,2$ for $m=2$, and for $m\ge4$ jump from zero to 4 and traverse $[2,m]$ ending at 2.

At zero input the only remaining cases are $m=3,4$. For $m=3$ take $q=2,b=1$ and the two index paths $(0,1,3)$ and $(0,2,3)$. For $m=4$ the two orders below list each branch followed by its arm, in spine order:
\[
 (0,8,9\mid2,1\mid4,3\mid6,7,5),\qquad
 (1,2,0\mid5,6\mid9,8\mid7,3,4).
\]
The joins are four. This proves sufficiency.
\end{proof}

\begin{corollary}[Using preceding unit arms]\label{cor:round416}
In a word over $A,B,U$ with an even number of size-five letters, expand into $X,Y$ and pair the occurrences of $Y$ consecutively from the start. For each pair let $k$ count the intervening $X$'s and let $l$ count the $X$'s immediately preceding the pair, stopping at the previous pair or the start. Put $m=k+2$. It suffices that for every pair either
\begin{enumerate}
\item $m$ has at most two ones in binary, or
\item $l\ge 1+2^{\lceil\log_2 m\rceil}-m$.
\end{enumerate}
The word returns shift zero to zero. Any finite sequence of blocks of sizes at least five may follow. A nonempty construction has full binary completion of template complexity two.
\end{corollary}
\begin{proof}
Single $X$ steps preserve zero. For the second case assume $m$ has at least three ones. Put $2q=2^{\lceil\log_2 m\rceil}$ and $d=2q-m$. Then $q\ge4$ and $m\ge q+3$. The last $d+1$ preceding unit arms can yield shift $2d$. Indeed use branch indices $2j+p$ and terminal indices $2j+1-p$ for $0\le j\le d$, starting at $j=d$ and ending at $d-1$. These adjacent endpoints are available by Lemma~\ref{lem:complete-dyadic-endpoints}, and the join is four. Apply the even-input construction in Theorem~\ref{thm:return416} with $s=2d$ and $b=q$. This returns zero. Induct over the pairs, use single steps on the trailing units and apply Theorem~\ref{thm:runs414} and the full-core reduction.
\end{proof}

For instance $YX^5Y$ cannot itself return zero to zero, but $X^2YX^5Y$ can.

\subsection{Retaining several shifts across paired long arms}

Let $P_m=YX^{m-2}Y$ for $m\ge2$. Its size is $n=2m+2$. We measure even shifts in units of two in this subsection. A scaled input $s$ and first and last branch indices $2a+p,2h+p$ give output $a$ in these units, and the join has length
\[
                         2(m+1+s-h).
\]
We retain one of two sets of attainable scaled shifts,
\[
                         Z=\{0\},\qquad F=\{1,3,7\}.
\]
Retaining a set means that every member is available in both signs. The orders can be different for different members.

\begin{theorem}[Two sets of shifts]\label{thm:states417}
Start with a continuation admitting shift zero. Prepend, in arbitrary order, single $X$ steps and parts $P_m$ with $m$ in the union of the following sets:
\begin{enumerate}
\item $2\le m\le25$, excluding 14 and 22,
\item all $m\ge2$ having at most two ones in binary,
\item $m=b+c$ where $b\ge16$ is dyadic and $c\in\{3,5,7\}$.
\end{enumerate}
After every part one can retain $Z$ or $F$. One may also use $m=14,22$ when entering from $F$. The final part $P_m$ may have arbitrary $m\ge2$ if only a common output is required. A nonempty construction has full binary completion of template complexity two.
\end{theorem}
\begin{proof}
A single $X$ with branch at $p$ and terminal at $1-p$ returns to zero since $2(s+1)$ is dyadic for every retained $s$.

For the finite range use \texttt{anc/binary417/orders.txt}. Its 2745 rows give $m,a,h$ and the two permutations in spine order with each arm following its branch. The program \texttt{verify.py} checks the two ends, both permutations, the spine and arm differences and alternating signs. For $S=Z,F$ take the set of $a$ in rows for which $m+1+s-h$ is dyadic for some $s\in S$. For each allowed input the set contains zero or all of $F$. This proves the first assertion including the extra transitions from $F$.

For the second family beyond the finite range write $m=q+b$ with $q\le b$ dyadic, so $b\ge16$. From $Z$ apply Theorem~\ref{thm:return416}. From $F$ we preserve each $s\in F$. Take $a=s$ and $h=a+q+1$, giving join $2b$. Translate the two arm assignments of Theorem~\ref{thm:return416} for parameter $m-a$ up by $2a$ positions, and use unit pairs $(2j+p,2j+1-p)$ for $0\le j<a$. Only the spine order needs to be chosen again. In scaled indices $j$ the path must go from $a$ to $h$ on $[0,m]$, omitting $a+q$ in the negative sign or $a+1$ in the positive sign.

For $q=1$ traverse $[0,a]$ from $a$ to $a-1$, jump to $a+3$ and traverse $[a+2,m]$ ending at $a+2$. For $q\ge2$ in the negative sign traverse $[0,a+q-1]$ from $a$ to $a+q-1$, jump to $a+q+3$, then finish on $[a+q+1,m]$ at $h$. In the positive sign for $a\ge3$ traverse $[0,a]$ from $a$ to $a-2$, jump to $a+2$ and finish on $[a+2,m]$ at $h$. For $a=1$ start with $1,0$, jump to 8 if $q=2$ and to 4 otherwise, then finish on $[3,m]$ at $h$. The endpoints in each interval are distinct and the four-position exception of Lemma~\ref{lem:complete-dyadic-endpoints} does not occur. This proves preservation.

For the third family take the twelve rows in \texttt{marked.txt} in the same format, with base parameter $M=12+c$. For each $c$ the three rows with $h=c+1$ give $a=1,3,7$ from zero after extension. The fourth gives $a=0$ with $h=c+1+s$ for some $s\in F$. The base rows are used for their internal edges only. In each sign the unit branches at scaled indices $M-1,M$ are consecutive on the spine. Replace this edge by a detour through $[M+1,m]$, in order from $M+1$ to $M+2$ when entered from $M-1$, reversing for the opposite direction. Both exterior jumps have scaled length two. The interval has length $b-12\ge4$, so the traversal exists. Use the ordinary unit pairs at the added indices. This preserves both ends and the required signs, and the actual join is $2b$. Thus $Z$ gives $F$ and $F$ gives $Z$.

Finally, for an unrestricted last part with $m\ge4$ choose $h=m$, $a=m-2$. Use the two orders for $P_2$ of Theorem~\ref{thm:return416} translated by $2a$, with unit pairs below as above. Both signs omit $m-1$ in scaled indices. Traverse $[0,m-2]$ from $m-2$ to $m-4$ and jump to $m$. The join is $2(1+s)$. The finite range already handles $m=2,3$. Apply the full-core reduction.
\end{proof}

In particular, expand any word over $A,B,U$ having an even number of size-five letters and pair successive occurrences of $Y$ in prepending order. The intervening counts of $X$ within pairs may all be chosen independently from zero through eleven, and the last count is unrestricted if the word ends at that pair. Unpaired $X$ steps between pairs are unrestricted.

\begin{proposition}[Sharp cutoff for a separate unit step]\label{prop:cut417}
At input zero, $P_{14}$ followed by a single $X$ cannot be placed in both signs if each part is placed on its own initial interval, retaining the continuation intact at each step. Here the intermediate shift must be common to both signs.
\end{proposition}
\begin{proof}
First consider the negative order. The last branch in the negative placement on $[0,29]$ has a terminal above it in index order. Its join to 30 is therefore even, and all branches are even by alternation along dyadic spine edges. Write the first and last indices as $2a,2h$. The separate $X$ has its negative branch at zero. Hence $15-h$ and $1+a$ are powers of two, both in $\{1,2,4,8\}$.

Among the even indices one position $H$ is omitted. If $H=0$ the two neutrals are $0,1$. Otherwise there is an exceptional gap with positions $H-1,H,H+1$ containing both neutrals and one terminal. If both neutrals are odd their branches must be at $H-2,H+2$. If one is even, the odd neutral belongs to a branch at distance two from $H$ and the other branch is at dyadic distance at least two from $H$. Thus $|h-a|$ is one more or one less than a power of two. Among the nonzero values
\[
             |16-b-t|,\qquad b,t\in\{1,2,4,8\},
\]
only 7 has this property. This leaves $(a,h)=(0,7)$ or $(7,14)$.

If $a=0$, the positive placement of the same intermediate shift would contradict Theorem~\ref{thm:return416}, since $14$ has three ones in binary. If $(a,h)=(7,14)$, reflect the negative indices by $i\mapsto29-i$ and reverse the spine, keeping each arm attached to its branch. This gives a positive internal order with first index 1 and last index 15. The necessity argument of Theorem~\ref{thm:return416} forces the last index minus three to be dyadic even before testing the join, whereas $15-3=12$. This proves the obstruction.
\end{proof}

The cutoff concerns the stipulated division into parts. Joint placements across the division remain available in principle.

\begin{theorem}[Separate intermediate shifts]\label{thm:separate417}
Starting with shift zero, prepend an arbitrary finite sequence of $X$ and $P_m$ with $2\le m\le25$. Both orders exist with a common final shift. One may additionally prepend either a single $Y$ or one $P_m$ of arbitrary size $m\ge2$ at the end. Every nonempty construction gives template complexity two for the full binary completion.
\end{theorem}
\begin{proof}
Keep an ordered pair $(S_0,S_1)$ of sets of scaled shifts, using $S_p$ for sign $p$. At an intermediate stage the two orders need not have the same shift. The initial pair is $(Z,Z)$. On $P_m$ replace each coordinate by
\[
 \{a:\text{ a row }(p,m,a,h)\text{ exists with }m+1+s-h
       \text{ dyadic for some }s\in S_p\}.
\]
The 5790 rows of \texttt{ind.txt} contain these four fields followed by the permutation for that sign, checked as in Theorem~\ref{thm:states417}. On $X$ replace each coordinate by $Z$ if it contains an $s$ with $1+s$ dyadic, and by the empty set otherwise. These transitions are monotone under coordinatewise inclusion.

The program \texttt{verify.py} closes the initial pair under the transitions, discarding any pair containing a retained pair coordinatewise. The resulting eleven pairs are the initial pair and its one-step images for
\[
                 m=7,11,13,14,15,19,21,22,23,25.
\]
For each of the eleven pairs the verifier checks that its coordinates intersect, each coordinate contains some $s$ with $1+s$ dyadic, and each of its 25 images contains one of the eleven pairs coordinatewise. These 275 tests suffice by induction. In particular the output can be made common whenever the sequence ends.

For an additional $P_m$ with $m\ge4$, use the last construction of Theorem~\ref{thm:states417} with the input chosen separately in each sign. For a final $Y$ use branch $1+p$ and arm $(0,2-p)$. The join is $2(1+s)$ and the common output in original units is one. Apply the full-core reduction.
\end{proof}

Thus for an even number of size-five letters the intervening counts within the successive pairs may range independently from zero to 23. If the last letter is $B=XY$, an odd number of size-five letters is also allowed under this bound on the completed pairs.

\begin{proposition}[First failure with independent shifts]\label{prop:cutoff417}
With the same division into separate initial intervals, $P_{26}$ followed by $X$ fails even when the signs may use independent intermediate shifts.
\end{proposition}
\begin{proof}
Repeat the negative argument of Proposition~\ref{prop:cut417}. Now $b=27-h$ and $t=1+a$ are powers of two at most 16. The distance $|h-a|=|28-b-t|$ is nonzero and must differ from a power of two by one. For the 25 ordered choices of $b,t$ the possible distances are
\[
 4,8,10,11,12,16,18,19,20,22,23,24,25,26 .
\]
None qualifies. This proves sharpness for the separate placement rule.
\end{proof}

\subsection{Joint placements across the first failed cut}

Write $P_1=X$ for convenience, and retain the scaled shifts of Theorem~\ref{thm:separate417}. A joint placement allows the branches of two successive parts to interleave on their combined interval. The continuation below this interval is still translated intact.

\begin{lemma}[Crossing the cut]\label{lem:cross418}
Let $b\ge16$ be a power of two. From input zero each of the three words
\[
                      P_{b+10}P_j,\qquad j=1,2,3,
\]
admits every common scaled output in
\[
                       R=\{1,2,3,5,6,7\}.
\]
For $j=1$ even a joint placement cannot give output zero.
\end{lemma}
\begin{proof}
Use \texttt{special.txt} in \texttt{anc/binary418}. For $b=16$ its 36 rows give $j,a,p$ and the signed permutation. The arm lengths in spine order are those of $P_j$ followed by those of $P_{26}$. If $n$ is the combined size, the first branch is $2a+p$ and the last is $n-32+p$. In the $P_{26}$ portion the branches at $n-4+p,n-2+p$ have unit arms and are consecutive on the spine. All these assertions, both permutations for each key, the alternating charges and the dyadic edges are tested in \texttt{verify418.py}.

Here is the extension used throughout this subsection. To add $k\ge2$ unit branches at such a marked edge, use the new pairs
\[
             (n+2i+p,n+2i+1-p),\qquad 0\le i<k .
\]
From the lower marked branch visit the even indices $i$ in increasing order, then the odd indices in decreasing order, then the upper marked branch. Reverse the traversal if necessary. The exterior jumps have length four and the interior jumps have length two or four. All new pairs appear after the previous signs in increasing index order, preserving alternation. With $k=b-16$ the new join is $32+2k=2b$, as required. For $k=0$ make no change.

For the last assertion suppose the negative placement starts at zero. The next branch, with a long arm, has index $2t$ with $t$ dyadic. The branch meeting the continuation is at $2h$, where $d=b+12-h$ is dyadic. Indeed the combined size is $2(b+12)$ and all branches have even indices. The same two-neutral argument as in Proposition~\ref{prop:cut417} applies to the two long-arm branches, regardless of the additional unit branch. Thus
\[
                     |h-t|=|b+12-d-t|
\]
must differ from a power of two by one. Both $d,t$ are powers at most $b$. If the distance is even it must be two, forcing $d+t=b+10$ or $b+14$, each having at least three binary ones. If odd, exactly one of $d,t$ equals one. Writing the other as $u$, the distance is $b+11-u>0$, so $b+10$ or $b+12$ would be the sum of $u$ and a power of two. Again this is impossible.
\end{proof}

\begin{theorem}[Arbitrary repetitions across the cut]\label{thm:joint418}
Put $C=\{1,2,3,4,5,7,8,9,10,11,12,13\}$. Starting with a continuation admitting shift zero, prepend any finite sequence of parts $P_m$ with
\[
 m\in[1,43]\cap\mathbb Z
 \quad\text{or}\quad m=2^r+c,\qquad r\ge6,\quad c\in C .
\]
There is a common final shift, with the initial continuation intact. Every nonempty construction has full binary completion of template complexity two.
\end{theorem}
\begin{proof}
Retain the eleven pairs of sets in Theorem~\ref{thm:separate417}, together with $(R,R)$. Say that a pair of attainable sets suffices for continuation if it contains one of these twelve pairs coordinatewise. All twelve have intersecting coordinates.

For $m\le43$ use the single-part transitions of Theorem~\ref{thm:separate417}, adding the 12251 signed rows in \texttt{single.txt} for $26\le m\le43$. Each row gives $p,m,a,h$ and the order. The scaled input $s$ is usable when $m+1+s-h$ is dyadic. For $m=2^r+c$ use the 1390 rows in \texttt{marked.txt} of the same format with base size parameter $M=26$ or 40. The two highest possible branch positions $2M-2+p,2M+p$ are joined on the spine and have unit arms. Extend the marked edge as in Lemma~\ref{lem:cross418} by $m-M\ge2$ unit branches. Use a row when
\[
                        h=c+1+s,
\]
so that the join has length $2^{r+1}$. Thus only the twelve choices of $c$ enter this test, independently of $r$. The verifier checks every order and mark directly.

For clarity, let $T_i$ denote the coordinatewise transition for one of these 55 types. The verifier tests the following finite induction for each retained pair $S$ and each $i$.
\begin{enumerate}
\item If $T_i(S)$ suffices for continuation, consume this part.
\item Otherwise its coordinates intersect, so one may finish if this is the last part. For every next type $j$ test whether $T_j(T_i(S))$ suffices for continuation.
\end{enumerate}
Among all required second tests the only failures have $S=(\{0\},\{0\})$, first type $26,42$ or the family $2^r+10$, and second type $1,2,3$. These nine combinations are precisely covered by Lemma~\ref{lem:cross418}, giving $(R,R)$ directly from the incoming pair. This accounts for all 660 first tests and every required successor. Each stage processes one or two parts. Monotonicity and the full-core reduction give the result.
\end{proof}

In particular, for words over $A,B,U$ with an even number of size-five letters, the counts of unit arms within consecutive pairs of long arms may vary independently from zero through 41. There is no bound on the number of intervening single unit steps between these pairs. This includes arbitrarily many repetitions of the obstruction of Proposition~\ref{prop:cutoff417}.

\subsection{Unbounded pairs and arbitrary runs of unit arms}

We continue to use scaled shifts. Write
\[
 G(s)=\min\{2^i:2^i\ge s+4\}-s,\qquad
 D(s)=\min\{2^i:2^i>s\}-s
\]
for nonnegative integers $s$, with nonnegative exponents. In particular $4\le G(s)\le s+6$ and $D(s)\le G(s)$. In the constructions below an ordinary column $j$ consists of a unit branch at $2j+p$ and its terminal at $2j+1-p$. A path of column indices is understood to have dyadic differences.

\begin{lemma}[A part with an arbitrary unit run]\label{lem:unit419}
Suppose the input is $s$ and $r=m-G(s)\ge16$. For every $t\ge0$ the word $P_m X^t$ admits a common scaled output $v$ satisfying
\[
                         3G(v)\le r+12 .
\]
\end{lemma}
\begin{proof}
Take $Q$ to be the largest power of two at most $r$. Put $q=Q$ if $r-Q\le Q-4$, and $q=Q/2$ otherwise. Write $a=r-q$. Then $q\ge8$ and $3G(a)\le r+12$. Indeed in the first case $G(a)\le\min(a+6,q-a)$, so twice the first bound plus the second suffices. In the other case $r=2Q-\delta$, $1\le\delta\le3$, and $a=3Q/2-\delta$, giving $G(a)\le Q/2+\delta$.

First suppose $t<D(a)$. Put
\[
 M=m+t,\qquad x=a+t,\qquad h=x+q+1=M+1-G(s).
\]
Use columns $0$ through $M$. On $[x,h]$ put the arm assignment of Theorem~\ref{thm:return416} for separation $q+1$, translated by $2x$. Explicitly, the two long-arm branches are at $2x+p,2h+p$. Their arm lists are respectively
\[
\begin{array}{c|cc}
 p&\text{first arm}&\text{second arm}\\\hline
 0&(2h-2,2h-3)&(2h-1,2h+1)\\
 1&(2x+2,2x)&(2x+3,2x+4).
\end{array}
\]
The unit branches strictly between these two have scaled indices $x+1$ through $h-2$ for $p=0$ and $x+2$ through $h-1$ for $p=1$. Their terminals are one below the branch for $p=0$ and one above it for $p=1$. All columns outside $[x,h]$ are ordinary. This gives both alternating orders as soon as we connect the branches. The last join has length $2G(s)+2s$.

Start the spine with $a,a+1,\ldots,x$. The initial $t$ unit branches now precede the first long arm as required. We next visit $[0,a-1]$ and enter the upper portion at $x+u$. Our interval traversals use Lemma~\ref{lem:complete-dyadic-endpoints}.
\begin{itemize}
\item For $a=0$ we have $t=0$ and enter directly with $u=1$ for sign zero or $u=2$ for sign one.
\item For $a=1,2,3$ use the following lists after $x$, before the upper portion. These are all cases since $t<D(a)$.
\[
\begin{array}{cc|c|c}
a&t&\text{list}&u\\\hline
1&0&0&3\\
2&0&1,0&2\\
2&1&1,0&5\\
3&0&1,2,0&5
\end{array}
\]
\item For $a\ge4$ and $t\le1$, traverse $[0,a-1]$ from $x-4$ to $x-2$ and take $u=2$.
\item For $a\ge4$ and $t\ge2$, let $L$ be the least power strictly above $t$. Since $t<D(a)$, $L$ is at most the largest power at most $a$. Enter $[0,a-1]$ at $x-L$ and end at
\[
 y=\begin{cases}x+2-L&L-t\ge3,\\
                  x+2-2L&L-t\le2.
    \end{cases}
\]
Both endpoints are in the interval. In the second case this uses $a\ge L$ and $t\ge L-2$. Their distance is at least two since $L\ge4$, so the exceptional middle pair cannot occur. Take $u=2$.
\end{itemize}
Each entry and exit jump is dyadic. For sign zero traverse $[x+1,h-2]$ from $x+u$ to $h-2$, jump to $h+2$, and traverse $[h,M]$ ending at $h$. For sign one traverse $[x+2,M]$ from $x+u$ to $h$. Here $u\le5$, $q\ge8$ and $M-h\ge3$, so all endpoints are available and the exceptional pair is avoided. This proves the assertion with $v=a$.

Finally if $t\ge D(a)$, first use the construction for $t=0$. Place the $t$ unit branches separately on $[0,t-1]$ in scaled indices, with last index $t-D(a)$ and first index zero unless the last is zero and $t>1$, when we take first index one. For $t=1$ use the singleton. The join is $2(a+D(a))$. Thus $v\in\{0,1\}$ and $3G(v)\le21\le r+12$.
\end{proof}

\begin{theorem}[Chains with a one-sided size condition]\label{thm:chain419}
From shift zero prepend
\[
                    X^{t_0}P_{m_1}X^{t_1}\cdots P_{m_k}X^{t_k}
\]
with $k\ge1$ and arbitrary nonnegative $t_i$. It suffices that
\[
                 m_1\ge20,\qquad 3m_{i+1}\ge m_i+56\quad(1\le i<k).
\]
There is a common output and the full binary completion has template complexity two.
\end{theorem}
\begin{proof}
The leading units preserve zero. Apply Lemma~\ref{lem:unit419} successively. After $P_{m_i}X^{t_i}$ the cost $G$ is at most $(m_i+8)/3$ since the incoming cost is at least four. The next size therefore exceeds or equals this cost plus sixteen. Apply the full-core reduction.
\end{proof}

We next remove the comparison altogether when two parts are separated by any number of unit arms. The small second part can be placed inside the interval of the first.

\begin{lemma}[Placing a shorter word inside a part]\label{lem:inside419}
Let a word $W$ of size $2N$ admit both placements from zero with a common shift. If $m\ge N+7$, then $P_mW$ admits both placements from zero with a common shift.
\end{lemma}
\begin{proof}
Put $l=m-2$, $x=l+N$, $h=x+2$. Place $W$ on the $N$ columns beginning at $l$ using its original orders. Use the assignments for $P_2$ on columns $x,x+1,h$, with branches at $2x+p,2h+p$. Thus the join from $W$ is unchanged and the last join has length two. The $l$ missing unit branches of $P_m$ occupy ordinary columns $[0,l-1]$. Let $B$ be the least power of two at least $N+3$. Since $B\le2N+4\le x$, traverse these columns from $x-B$ to $h-B$, between $x$ and $h$ on the spine. Both endpoints belong to the interval and differ by two. The entering and leaving jumps have scaled length $B$. This exhausts all columns and preserves the two sign patterns.
\end{proof}

\begin{theorem}[Two arbitrary pairs with unrestricted separation]\label{thm:two419}
For all $m,n\ge2$ and $t\ge0$, the word
\[
                              P_m X^t P_n
\]
admits both placements with a common output from shift zero. The continuation is translated intact and the full binary completion has template complexity two.
\end{theorem}
\begin{proof}
First note that a last $P_n$ can be placed from input $s$ whenever $n\ge G(s)+1$. Set $h=n+1-G(s)\ge2$ and use the $P_2$ assignment on $[h-2,h]$ with ordinary columns elsewhere. Start at $h-2$. If $h>2$ traverse $[0,h-2]$ ending at $h-3$, jump to $h+1$ and traverse $[h,n]$ ending at $h$. For $h=2$ jump from zero to four and traverse $[2,n]$ ending at two. In either case $n-h\ge3$. Also, from $s=0,1$ every $n\ge2$ works: take the last construction of Theorem~\ref{thm:states417} for $n\ge4$ and the zero-output orders of Theorem~\ref{thm:return416} with last scaled index $n$ for $n=2,3$. The join is $2(1+s)$.

For $m\le43$ and $n\le43$ use Theorem~\ref{thm:joint418}. If $m\le43<n$, apply that theorem to $P_m$ and at most one following unit, obtaining a scaled shift at most $m+1\le44$. For $t\ge2$ use its proof on $P_m X$ instead, retaining a pair of sets sufficient for continuation. Indeed each of the twelve retained pairs permits $X$ returning to zero, and if the first step does not suffice the second restores a retained pair. Hence the remaining units may return to zero. For $0\le s\le44$ one has $G(s)\le35$, so the last part fits.

Let $m\ge44$. With input zero Lemma~\ref{lem:unit419} gives the intermediate shift $a$ at $t=0$. If $t\ge D(a)$ we can reach zero or one and finish. Otherwise the output stays $a$. If $n\ge G(a)+1$ finish as above. In the remaining case set $W=X^tP_n$. This word admits both placements from zero, and its number of columns satisfies
\[
 N=t+n+1\le 2G(a)\le 2(m+8)/3\le m-7.
\]
Apply Lemma~\ref{lem:inside419} and the full-core reduction.
\end{proof}

\subsection{Removing the one-sided size condition}

The comparison in Theorem~\ref{thm:chain419} can be removed altogether. We retain its lower threshold of twenty, now applied independently to every paired part. The main change is to leave the unit branches of one part unplaced while inserting as many subsequent parts as necessary. All counts in the proof are in columns, and $D(v)$ denotes the distance to the next strictly larger power of two.

\begin{theorem}[Arbitrary changes of size]\label{thm:free420}
From a continuation admitting shift zero prepend
\[
             X^{t_0}P_{m_1}X^{t_1}\cdots P_{m_k}X^{t_k},
 \qquad k\ge1,\quad m_i\ge20,\quad t_i\ge0 .
\]
All parameters are integers and may be chosen independently. The resulting core has a common shift with the original continuation intact. Its full binary completion has template complexity two.
\end{theorem}
\begin{proof}
Leading units preserve zero. We start a stage at $P_m$ with input $s$ whenever
\[
                 g=D(s)\le m-4.
\]
Write $r=m-g$. The last branch has scaled index $r+1$ before any subsequent parts are added. This gives join $2(s+g)$ in the original indices. A run of $t\ge D(v)$ unit branches following shift $v$ can always be placed separately with output zero or one, as at the end of Lemma~\ref{lem:unit419}. Such an output starts any next part.

\paragraph{Short initial intervals.}
If $4\le r\le15$, put $a=r-1$. For the following run of $t$ units it suffices to treat $0\le t<D(a)$, since otherwise we may first use $t=0$ and place the run separately. Write $x=a+t$, $h=x+2$, $M=m+t$. Use the $P_2$ assignment on $[x,h]$ with ordinary columns elsewhere. Traverse $a,\ldots,x$, then $[0,a-1]$ from $i$ to $j$, then $[h,M]$ from $x+u$ to $h$. Here $M-h=g-1\ge4$. For clarity the following bounded test specifies the choices. For each $3\le a\le14$ and $0\le t<D(a)$ try distinct $i,j\in[0,a-1]$ and $3\le u\le6$, omitting the middle pair if $a=4$. Require $x-i$ and $x+u-j$ dyadic. The loop in \texttt{anc/binary420/check420.py} succeeds in every case. Lemma~\ref{lem:complete-dyadic-endpoints} gives both traversals. The output $a$ has $D(a)\le8$.

For $r\ge16$ take $q$ to be the largest power at most $r$ and set $a=r-q$. If $D(a)\le13$, use the construction of Lemma~\ref{lem:unit419} with this $q,a$ and $g$ in place of $G(s)$. The construction for $t<D(a)$ uses only $q\ge8$ and the indicated endpoint conditions. To allow short upper intervals put $x=a+t$, $h=x+q+1$, $M=m+t$ as there. For sign one use the same traversal of $[x+2,M]$ ending at $h$. For sign zero and $g=1$, finish the first upper traversal at $h-2$ and jump to $h$. For $g=2$, end it at $h-4$ and append $h-2,h-3,h+1,h$. For $g\ge3$ use the original two intervals. The endpoints are valid since $q\ge16$ and the entry is at most $x+5$. Thus the next stage can start in every case just treated.

\paragraph{Reserving the long part.}
It remains to treat $D(a)>13$. The long branches are at $x$ and $h=x+q+1$, initially $x=a$. Use the arm assignments of Lemma~\ref{lem:unit419} on $[x,h]$. Leave the unit branches of $P_m$ for the final traversal. The top index is $M=h+g-1$. Below $x$ the first $K$ columns are free. The current first branch is at $v=K+z$, initially $K=a,z=0$. During continued insertion we have
\[
              K\ge8,\qquad z\in\{0,3\},\qquad
              x+D(v)\le q .
\]
This holds initially since $D(a)\le q-a$ and $D(a)>13$ implies $a\ge16$.

For an insertion of length $n$ translate everything already specified upwards by $n$ columns, increasing $x,h,M$ by $n$. Place the inserted part on $n$ consecutive columns starting at $T$, with relative first and last branch indices $e,w$. For a desired scaled join $d$, the intervening free length $b$, new left length $T$ and output $v'$ are
\[
        b=d+w-n-z,\qquad T=K-b,\qquad
        v'=T+e=v+n-d+e-w.
\]
Then $K'=T,z'=e$. All previous free intervals other than the left interval translate intact. The total free length below $x$ stays equal to $a$.

\paragraph{Insertion rules.}
Write $c=D(v)$. While $c>13$ let $2L=v+c$, so $L\ge16$ and $v\ge L$. If there is no next part, finish. If the next item is $P_f$ with $f\ge c+4$, finish this stage and start the next at that item. Otherwise apply the following rules.
\begin{enumerate}
\item For $X$ take $n=1$, $e=w=0$. Use $d=L$ if $v+1-L\ge8$ and $d=L/2$ otherwise. Thus $8\le T=v+1-d\le L-1$, $b\ge4$, and $D(v')\le c-1$.
\item For $P_f$ put $n=f+1\ge21$, $J=c-n\ge-4$, $d=L$. If $J\ge5$, take $(e,w)=(3,0)$. Then $b=L-n-z\ge J-z\ge2$, $T=v+n-L\ge n$ and $v'=L-J+3\le L-2$. Hence $D(v')\le J-3$.
\item For $J\le4$ take $(e,w)=(0,9)$. Then $b\ge J+9-z\ge2$, $T=v'=L-J-9\ge n-9\ge12$, and $D(v')\le J+9\le13$. This ends ordinary insertion.
\end{enumerate}
The two required orders for $P_f$ follow from the arm assignments of Theorem~\ref{thm:return416} with separation $d_0=3,9$. More explicitly, for endpoints $0,d_0$ use scaled indices $0,\ldots,d_0-2$ followed by $[d_0,f]$ from $d_0+2$ to $d_0$ in sign zero. In sign one use zero followed by $[2,f]$ from 2 to $d_0$. Reverse the spine with its attached arms for $(3,0)$. The first two rules preserve the displayed inequality for the updated $x$. The first intervening gap created has length at least five since initially $z=0$.

\paragraph{Leaving the reserved construction.}
If $c\le13$ is reached, inspect the entire next run of $t$ units, possibly empty. For $t\ge c$ finish the reserved construction and place that run separately. For $0<t<c$ place those units on $[K,K+t-1]$ in increasing order after translating the old placement by $t$. The join is $z+1$, a power of two, and the new output is $K$. Its cost is at most $c+z\le16$ since $K+c+z$ is dyadic. For $t=0$ simply retain $v$. In each case any next $P_f$ can start since $f\ge20$. Each operation consumes an item or ends the stage, and every stage consumes at least its initial part.

\paragraph{Filling all remaining intervals.}
Except after the third insertion rule we have $x\le q-1$, including after the possible final run of fewer than $c$ units. After that rule the updated $x$ is at most $q-J$ by the incoming bound, and at most $q+8$ even after the final run since its length is at most $J+8$. In this latter case $K\ge12$.

In sign one start at $x$, jump to $x+2$, ascend through $h-1$, then traverse $[h,M]$ from $h+1$ to $h$ if $g>1$, using just $h$ if $g=1$. In sign zero ascend from $x$ through $h-2$ and complete the upper traversal as above, shortening the ascent to $h-4$ for $g=2$. Both paths contain in increasing order the entire interval $[x+2,h-4]$.

For each free interval $[u,w]$ below $x$ put $j=\max(x+2,u+q)$. Replace the edge $j,j+1$ by a traversal of $[u,w]$ from $j-q$ to $j+1-q$, with both exterior jumps $q$. Indeed the rightmost interval ends at $x-1$ and has at least five positions if an insertion occurred, so removing its final two translated positions leaves at least three. Other intervals have length at least two. Only the leftmost interval can lose positions at the lower end, at most one if $x\le q-1$, otherwise at most ten out of at least twelve. If there was no insertion the sole interval has length $a\ge16$ and $x=a\le q-14$. Thus $j+1\le\min(w+q,h-4)$ in every case. The chosen endpoints are the first two of the original free interval unless it is the leftmost, whose length is at least eight. The middle-pair exception never occurs. The translated intervals are disjoint, so all replacements coexist.

Use ordinary columns on the inserted traversals. These are exactly the previously reserved unit branches of $P_m$, since the free length below $x$ is $a$ and the number above it, excluding the two long branches and the omitted index, is $q-1+g-1$. The sum is $m-2$. The signs alternate on each placed interval and the initial join is preserved. This completes the induction. Apply the full-core reduction.
\end{proof}

\subsection{Arbitrary changes of size down to four}

The following refinement permits all but the two smallest paired parameters. We continue to count columns, so that $P_f$ has length $f+1$ and an individual $X$ has length one.

\begin{theorem}[Independent paired parameters at least four]\label{thm:four421}
From a continuation admitting shift zero prepend any finite sequence of $X$ and $P_f$, $f\ge4$. There is a common output with the original continuation translated intact. For a nonempty sequence the full binary completion has template complexity two.
\end{theorem}
\begin{proof}
Use the construction of Theorem~\ref{thm:free420} with the following changes. A stage may now start at $P_m$ if $g=D(s)\le m+1$. In particular any shift of cost at most five permits a fresh start at every paired part under consideration. Independent unit runs of length at least $D(s)$ are handled as before.

\paragraph{Starting orders.}
Put $r=m-g$. For $-1\le r\le15$ let $h=r+1$. We need orders for $P_m$ with last scaled index $h$ and, when necessary, for $P_mX^t$ with last scaled index $h+t$. The 287 rows in \texttt{anc/binary421/starts.txt} give the base parameter $f$, $h,t$, the first scaled index $a$ and both permutations. For $4\le f\le22$, $0\le h\le\min(16,f)$, the row for $t=0$ gives an output $a_0$ of cost at most four. For each $0<t<D(a_0)$ a row gives another output of cost at most four. Longer runs can follow separately. For $m>22$ use $f=21$ or 22 of matching parity. The two unit branches at scaled indices $f+t-1,f+t$ are consecutive on the spine within $P_f$. Insert $m-f$ unit branches there by Lemma~\ref{lem:cross418}. All required keys, permutations, arm and spine differences, signs, positions and marks are checked by \texttt{verify421.py} in the same directory.

For $r\ge16$ take $q$ the largest power at most $r$, and $a=r-q$. For $D(a)\le5$ the short-run construction in Theorem~\ref{thm:free420} applies unchanged. The output after the run has cost at most five. Otherwise $a\ge8$ and we use the reserved placement.

\paragraph{Continuing states.}
Use $x,K,z,v$ of Theorem~\ref{thm:free420}. Maintain
\[
 x+D(v)\le q,\qquad K\ge5,\qquad 0\le z\le3,\qquad v=K+z\ge8,
\]
excluding $v=11$ with $z\ne0$ and $(v,z)=(8,2)$. These conditions hold initially since $K=x=a$, $z=0$ and $D(11)=5$. Stop at the end or when the next length $n$ satisfies $n\ge c=D(v)$. In the latter case the next paired part can start immediately, or a unit step can return to zero.

For $n<c$ put $J=c-n\ge1$, $2L=v+c$, and use the insertion formula
\[
 b=d+w-n-z,\qquad T=K-b,\qquad u=T+e
\]
with join $d$ and offsets $(e,w)$. Require $b=0$ or $b\ge2$, and $T\ge2$. There are two sufficient tests.
\begin{enumerate}
\item Continue with $K'=T,z'=e,v'=u$ satisfying the state conditions. For the first inequality it suffices that $D(u)\le J$.
\item Finish with $e\in\{0,1,3\}$, $D(u)\le5$, and either $D(u)=1$ or $D(T)\le5$. Require $T\ge3+D(u)-J$.
\end{enumerate}
In the second case treat a following run of $t$ unit steps separately if $t\ge D(u)$. For $0<t<D(u)$ attach the run in increasing order at $T$, translating the old placement up by $t$ columns as before. The join is $e+1$ and the output $T$ costs at most five. Without a run use $u$.

\paragraph{Existence of the insertions.}
For $8\le v<64$ and either $X$ or $4\le f\le14$, the verifier checks every continuing state with $n<c$. It tries joins $1,2,4,8,16,32,64$, using $(0,0)$ for $X$ and the checked signed pairs of \texttt{anc/binary417/orders.txt} for $P_f$. One of the two tests succeeds in every case.

Otherwise for $X$ we have $L\ge64$. Use $d=L$ if $v+1-L\ge12$ and $d=L/2$ otherwise. This gives $b\ge2$, $12\le T\le L-1$ and $D(T)\le J$, so continue. For $P_f$ we have either $L\ge64$ or $n\ge16$.
\begin{itemize}
\item For $1\le J\le3$ use $d=L$, $e=0$, $w=2$, changing $w$ to 3 if $L+2-n-z=1$. Since $L-n\ge J$, the change is needed only for $J\le2$. Thus $b$ is allowed and $T=L-J-w\ge L-5$, with $D(T)\le J+w\le5$. Here $L\ge 16$ and the finishing test holds.
\item For $J=4$ use $(e,w,d)=(3,1,L)$. Then $b\ge2$, $T=L-5$ and $u=L-2$. Here $L\ge32$ since $L\ge n+4$ when $n\ge16$. Continue.
\item For $J\ge5$ use $(e,w)=(2,0)$ with $d=L$ if $v+n-L\ge12$ and $d=L/2$ otherwise. The latter case requires $n<12$ and $L\ge64$. In either case $b\ge2$ and $T\ge12$. For $d=L$, $u=L-J+2$, while for $d=L/2$, $u\le L/2+13<L$ and $L-u=J-2-L/2$. Thus $D(u)\le J$ and we continue.
\end{itemize}
For $4\le f\le14$ all the offsets used in these rules are checked in the same table. For $f\ge15$ use separation two or three as in Theorem~\ref{thm:free420}, reversing the spine if needed. Explicitly, for $(0,2)$ use zero followed by $[2,f]$ from 4 to 2. For $(3,1)$ translate the two long arms of this assignment up one column, put a unit pair at zero and reverse the path starting with $1,0$ followed by $[3,f]$ from 4 to 3.

\paragraph{Short gaps.}
Use the final upper paths of Theorem~\ref{thm:free420} with $h=x+q+1$. In sign one the edges from $x+2$ through $h-2$ are available. The same holds in sign zero except when $g=2$, where the ascent ends at $h-4$ and the edge between $h-3$ and $h-2$ is traversed backwards. For a free interval $[l,w]$ the potential translated window is $[l+q,w+q]$. Start with the edge at $j,j+1$ where $j=\max(x+2,l+q)$. As before only the leftmost interval can require a lower trim. For a continuing state the trim is at most one, with length at least five. In the finishing case $x\le q-J+D(u)-1$ after the possible run. Thus $x+2-q\le T-2$ by the finishing test, leaving at least two positions. For a trimmed interval of length four use its last edge to avoid the forbidden middle pair.

If $g=2$ in sign zero and the rightmost interval has length two or three, use the reversed edge just described. Otherwise its first edge is in the ascent whenever its length is at least four and it is untrimmed. Any interval other than the rightmost ends at most at $x-3$ since a nonempty rightmost gap has length at least two. If there is only one interval it has the initial length $a\ge8$ and ends at $x-1$. In this case the lower trim cannot exceed five, since $J\ge1$ and $D(u)\le5$. If the trim leaves only two or three positions and $g=2$ in sign zero, again choose the last edge in reverse. The endpoints in the original free interval are permissible in each case. The translated edges are disjoint and the detours of Theorem~\ref{thm:free420} complete the orders. This proves the induction and the full-core conclusion.
\end{proof}

\subsection{Unrestricted chains of paired parts}

\begin{theorem}[Unrestricted paired chains]\label{thm:all422}
From a continuation admitting shift zero one may prepend any finite word in
\[
                        X,\quad P_f\quad(f\ge2).
\]
There is a common output for the two signs, with the continuation translated intact. For a nonempty word the full binary completion has template complexity two.
\end{theorem}
\begin{proof}
We give a computer-assisted proof. The finite certificates and the exhaustive recursion below are checked by \texttt{anc/binary422/verify422.py}. As before, read the word in order of prepending, write $P_1=X$, and count columns. Write $n(1)=1$, $n(f)=f+1$ for $f\ge2$. At shift $s$ put $g=D(s)$. Allow a fresh start at $P_f$ if
\[
 n(f)\ge g,\qquad (f,g)\notin\{(2,2),(2,3),(3,3)\}.
\]
In particular every part can start at cost one. A run of at least $g$ units may be handled separately with output zero or one by Lemma~\ref{lem:unit419}. We prove that each paired start consumes a nonempty prefix and permits another start if anything remains.

\paragraph{Low last index.}
Put $h=m+1-g$ for the starting $P_m$. If $h\le16$, take $f=m$ for $m\le22$ and otherwise take $f=21$ or 22 of matching parity. The rows of \texttt{starts.txt} give $f,h,t,j,a$ followed by the two signed orders for $P_f X^t$ with an additional $P_j$ if $j>0$ and no additional part if $j=0$. Their scaled endpoints are $a,h+t+(j+1)[j>0]$. For $f=21,22$ the last two columns have consecutive unit branches on the spine inside $P_f$, so extend by $m-f$ as in Lemma~\ref{lem:cross418}. This preserves the endpoints and gives the required join $2(s+g)$.

Use the row $t=j=0$ if the following unit run has length at least $D(a)$ for that row, and handle the run separately. Otherwise use the actual run length $t$ with $j=0$. The cost is at most four. If the next paired part cannot start, it is $P_2$ or $P_3$. The corresponding row with $j=2$ or $3$ consumes it and gives cost one. The sole cost-three exception requiring $P_3$ occurs at $(f,h,t)=(14,14,0)$.

\paragraph{Reservation and available space.}
For $h\ge17$ write $h=q+1+a$ with $q$ the largest power at most $h-1$. If $D(a)=1$ use the short-run construction of Theorem~\ref{thm:free420} with no appended units and finish the stage. Otherwise use its reservation with $x=K=a$, $z=0$, $v=K+z$. The last branch always has current index $x+q+1$. Keep a lower bound $H$ on $q-x$, initially $q-a$. After inserting $n$ columns decrease $H$ by $n$. With offsets $(e,w)$ and dyadic join $d$ the update is
\[
 b=d+w-n-z,\qquad K'=K-b,\quad z'=e,\quad
 v'=v+n-d+e-w .
\]
Normally $b=0$ or $b\ge2$, $K'\ge2$, $0\le e\le3$. We require $K+H\ge4$ at each stopping point. Forbid a gap of two when the only earlier insertion in this stage was a single $X$ with zero gap. The reason for this restriction appears in the final traversal.

\paragraph{Large states.}
For $v\ge16$ use the sufficient initial bound $H\ge B(c)$, $c=D(v)$, where
\[
 (B(1),\ldots,B(5))=(-11,-8,-4,-1,2),\qquad B(c)=c\quad(c\ge6).
\]
This holds initially. Stop at the end or if the next part can start. For $v\ge64$ put $2L=v+c$, $n=n(f)$ for the next part and $J=c-n$. Use $d=L$ unless specified otherwise.
\begin{itemize}
\item For $c\le5$ use $(0,0)$ for $X$, $(0,2)$ for $P_2$, and $(0,3)$ for $P_3$ at $c=3$ or $(1,2)$ for $P_3$ at $c=5$. These are all the failed starts. The new cost is $c-1$ for $X$ or $P_2$ and two for $P_3$. Direct substitution gives $B(c')\le B(c)-n$.
\item For $c\ge6$ one has $J\ge1$. For a paired part and $J\le3$ use $(0,2)$, changing to $(0,3)$ if $b=1$. For $P_3$ instead use $(2,1)$ here ($J\ge2$). For $P_2$ we have $J\ge3$ and no change is needed. In the ordinary rule $L-n\ge J$ so $b\ge0$ and the change is needed only for $J\le2$. The cost is $J+w$ for $e=0$, or $J-1$ for $P_3$, and $B(c')\le J$.
\item For $J=4$ and $f\ge4$ use $(3,1)$, giving $b\ge2$ and cost two. In all remaining cases use $(0,0)$ for $X$, $(2,1)$ for $P_3$ and $(2,0)$ for other paired parts. If $v+n-L-w<16$ change $d$ to $L/2$. Indeed this requires $n<17$, so the changed gap is at least two. With $d=L$ the gap is at least two as well, since $J\ge5$ or the part is small. In both cases $K'\ge16$ and $v'<L$ with $L-v'\le J$. For the changed join use $v'\le L/2+17<L$. Thus $B(c')\le J$.
\end{itemize}
Here all outputs remain at least 16 and decrease strictly. A single $X$ in these rules creates a gap larger than two, so the next gap cannot end one column below the right boundary. The offsets for $f\ge15$ are those justified in Theorems~\ref{thm:free420} and~\ref{thm:four421}, including reversals.

\paragraph{Finite recursion.}
For $16\le v<64$ check all four $z$ at $H=B(D(v))$. For smaller initial $a\ge3$ check $z=0,H=16-a$. The following recursion retains alternative placements of the same prefix. Its initial set $S$ consists of $(K,z)$ alone. At every node the empty suffix succeeds. For a next letter only the intersection of failed starts over $S$ needs testing. For each such $f$ form the union of all updated states using the displayed formula, joins $1,2,4,\ldots,128$ and the offsets below, keeping $K'+H-n(f)\ge4$. Also include placements from the parent set that insert the previous and current letters together, charging their combined length in the formula but only the current length against the current budget. In either update exclude $b=2$ if the letter immediately before the inserted block was $X$. Recurse with the new set and budget. An empty set fails.

On a unit step there is one further option. From every retained state a run of $D(v)$ units suffices to leave the stage. Maintain the least outstanding run length, initially infinite. Take its minimum with the current least cost and subtract one on reading $X$. At zero that branch succeeds. Reset to infinity on a paired step. This uses a placement at the beginning of the successful run, so the intermediate choices need not agree with it. Along any fixed placement history, $K$ is nonincreasing because each gap has length $b\ge0$. A two-letter replacement starts from the parent witness, so its new $K$ is bounded by the parent value even if it exceeds the discarded value. Thus every retained $K$ is bounded by the initial $K_0$. Since $H$ decreases by at least one per letter and retention requires $H\ge4-K\ge4-K_0$, the recursion terminates.

The single orders through 14 are checked from \texttt{anc/binary417/orders.txt}, with ordinary $X$. Above 14 use $(0,2),(0,3),(3,1)$ and reversals. The optional two-letter rows in \texttt{blocks.txt} give the two parameters in prepending order, $e,w$ and both signed permutations. The verifier checks the arm lists, both endpoints, bijectivity, dyadic differences and alternating signs before using any row.

For initial $a=5,11$ allow an additional first move for $X$ or $P_2$: use $d=2$, $e=0$, $w=n-1$, leaving $b=1$ at $x-1$ after translation. Deduct two extra units of budget throughout those branches, even for the ordinary alternatives. The verifier checks all initial cases with these conventions and finds no failing suffix.

\paragraph{Completing the paths.}
Use the upper traversals of Theorem~\ref{thm:four421}. For $a=5,11$, if the first move created a singleton at $x-1$, reserve it for the initial path below and exclude it from the list of free intervals used for detours. For each remaining interval translate it by $q$ and use the last two positions of the translated window whenever available. The leftmost window reaches at least $x+3$ by $K+H\ge4$, and every other window lies farther right. With the special singleton at $x-1$, start instead with $x,x-1,x+1$ in sign zero and $x,x-1,x+3,x+2,x+4$ in sign one, then ascend. The extra budget ensures the leftmost window reaches $x+5$. Thus the lower ends cause no difficulty.

In sign zero for $g=2$ the edge at the last two positions of a window ending at $x+q-1$ occurs in reverse. For a window ending at $x+q-2$, use the first edge only in sign zero with $g=2$, since the ascent then ends at $x+q-3$. In sign one and in sign zero with $g\ne2$, retain the last edge. This case means precisely one occupied column follows the gap below $x$. For a newly created gap the sole preceding insertion was then a single $X$ with zero gap. Such a gap has length at least three by the exclusion above. If it is the original left interval alone, $x=a+1$ and $q\ge16$, so its first edge is also available. Otherwise its first position is above the lower trim. All earlier windows end at most at $x+q-3$. These disjoint detours always use an extreme pair of the original interval, avoiding the middle-pair exception.

Finally for $a=2$ the only failed starts are $X,P_2$. Use the same singleton move, obtaining output one and $x=3,5$ respectively. The two free columns are $0,x-1$. Start with the following lists and then ascend from the last entry to the usual upper ending.
\[
\begin{array}{c|cc}
 x&p=0&p=1\\\hline
3&3,2,0,4&3,2,0,8,6,5,7,9\\
5&5,4,0,8,6,7,9&5,4,0,8,7,9
\end{array}
\]
If no insertion is needed use the original traversal of Lemma~\ref{lem:unit419} with the short upper endings of Theorem~\ref{thm:free420}. The free columns in every construction supply exactly the reserved unit branches, and all translations preserve the original join. Induction on the remaining word and the full-core reduction finish the proof.
\end{proof}

\subsection{An exact criterion for one unmatched long arm}

We now consider the complementary case of a single $Y$. The location of that arm matters. For a nonnegative integer $u$ let $\nu(u)$ be its binary digit sum and let $\lambda(u)$ be the minimum number of signed powers of two summing to $u$, allowing repetitions and taking $\lambda(0)=0$.

\begin{lemma}[Choosing the number of signed digits]\label{lem:digits424}
For every $u>0$ and $\lambda(u)\le j\le\nu(u)$ there is a representation of $u$ by $j$ signed powers of two with distinct exponents. Its largest power is at most the least power of two at least $u$. If the digit at exponent zero is negative, the representation can be chosen so that $u\equiv3\pmod4$, $u\ge7$, and the digit at exponent one is zero.
\end{lemma}
\begin{proof}
Opposite equal powers cancel and like equal powers combine. Thus a minimum representation has distinct exponents. Separating the units digit gives
\[
 \lambda(2b)=\lambda(b),\qquad
 \lambda(2b+1)=1+\min(\lambda(b),\lambda(b+1))\quad(b\ge1).
\]
Adjacent values differ by at most one since one can add or subtract one. Induct from $u=1$, doubling all terms for even $u$. For $u=2b+1$ use $+1$ and twice a representation of $b$ whenever $j\ge1+\lambda(b)$. This covers through $1+\nu(b)=\nu(u)$. The only remaining possibility is $j=\lambda(b)=1+\lambda(b+1)$. Use $-1$ and twice a minimum representation of $b+1$. Here $b$ must be odd, since $\lambda(2d+1)\ge\lambda(d)=\lambda(2d)$, and $b=1$ gives no strict improvement. Hence $b+1$ is even and the doubled terms are multiples of four. The upper bound on the largest power follows by induction since both halves rounded down or up are at most half the dyadic ceiling of $u$ for $u>1$.
\end{proof}

\begin{theorem}[One unmatched long arm at an arbitrary position]\label{thm:single424}
Read $X^kYX^t$ in prepending order, $k,t\ge0$, and put
\[
 m=k+t+1,\qquad Q=2^{\lfloor\log_2 m\rfloor},\qquad r=m-Q.
\]
With shift zero prescribed at the input and the continuation translated intact, the following are equivalent:
\begin{enumerate}
\item A negative placement exists.
\item Both signs admit placements with a common output.
\item $k\ge\lambda(r)$.
\end{enumerate}
In the affirmative case the full binary completion has template complexity two.
\end{theorem}
\begin{proof}
There are $m$ branches and $2m+1$ positions. In sign zero the branch meeting the continuation has index at most $2m-1$ because a terminal must follow. Its join to $2m+1$ is therefore even. Consecutive branch indices on the spine cannot differ by one, by alternation, so all branches occupy odd positions. Position zero is the sole neutral vertex. The branch with the long arm must be at one since it is joined to zero.

Write the branch indices as $2j+1$ and append the virtual continuation index $j=m$. The segment from $j=0$ to $m$ has $k+1$ signed dyadic steps. For $r>0$ all steps have magnitude at most $Q$. Cancel and combine equal powers below $Q$, cancelling opposite terms also at $Q$. The lower powers have total absolute value at most $Q-1$, so at least one positive $Q$ remains. Removing one gives a representation of $r$ by at most $k$ terms. For $r=0$ the inequality is automatic.

For sufficiency it is enough to construct a path on $0,\ldots,m$ ending at $m$, with $t$ entries before zero and $k$ entries strictly between zero and $m$. All steps must be dyadic in absolute value. Indeed for sign $p$ use the branch $1+p$ with arm $(0,2-p)$ at zero, and branch $2j+1+p$ with terminal $2j+2-p$ for $1\le j<m$. The virtual endpoint is $2m+1+p$. The signs alternate, and the first actual branch gives the same output shift in both signs.

\paragraph{Many steps.}
If $k\ge\lceil m/2\rceil$, start with $t,t-1,\ldots,1,0$, using just zero for $t=0$. Traverse $[t+1,m-1]$ starting at the largest power of two below $m$, which lies in the interval since $t+1=m-k\le\lfloor m/2\rfloor$. End at $m-1$, or at $m-2$ if the start is $m-1$ and the interval is not a singleton. These endpoints are available by Lemma~\ref{lem:complete-dyadic-endpoints}. Append $m$.

\paragraph{Fewer steps.}
Now $k+1\le\lceil m/2\rceil$. First construct the segment from zero to $m$. If $k+1\ge\nu(m)$, start with the binary expansion of $m$ and split a power of size at least four into equal halves until there are $k+1$ terms. This is possible since the final list of twos and at most one one has length $\lceil m/2\rceil$. Take these positive steps with the unit step last if present.

Otherwise $\lambda(r)\le k<\nu(r)$. Take the $k$ terms of Lemma~\ref{lem:digits424} for $r$ in decreasing order of magnitude and append the step $Q$. If the last signed digit was $+1$, move that unit step after $Q$. Before this rearrangement every nonempty partial sum of the signed digits lies in $[1,Q]$. Indeed the leading term is positive and dominates the sum of the remaining magnitudes. If it equals $Q$, the next term is negative and dominates all subsequent terms. If it is smaller, all magnitudes together sum to less than $Q$. Distinct partial sums follow by the same dominance applied to any consecutive sublist. In the rearranged case the new penultimate vertex is $m-1$, which exceeds $Q$ since $k<\nu(r)$ rules out $r=1$.

It remains to visit the unused indices of $[1,m-1]$ in a path out of zero and reverse this path to supply the prefix. If no negative unit step occurs, all used interior indices are even. The unused indices in increasing order therefore work. With a negative unit step, the last two interior vertices are $r+1,r$. All earlier partial sums are multiples of four, and $r\equiv3\pmod4$, $r\ge7$. Thus $Q\ge8$ and $r-1,r+2,r+3,r+4$ are all unused. Replace their increasing order by
\[
                  r-1,\quad r+3,\quad r+2,\quad r+4 .
\]
The jumps are four, one and two. Elsewhere the increasing traversal skips only isolated multiples of four. This supplies exactly the $t$ missing vertices. Apply the full-core reduction.
\end{proof}

For $k=1$ the criterion says that $m$ has at most two binary ones, recovering Theorem~\ref{thm:zero415} on its range. For $m=15$ it allows $k=2$ because $7=8-1$. The segment $0,8,7,15$ exhibits the saving over positive steps. The obstruction for smaller $k$ is specific to the prescribed interface and does not imply failure of uniform primality.

\subsection{Three consecutive long arms followed by units}

The single-arm obstruction has a counterpart for three long arms. Here the distance from a sum of two powers replaces the signed digit count. As before, words are read in prepending order.

\begin{theorem}[Three consecutive long arms]\label{thm:triple425}
Let $t\ge0$ and $N=t+4$. For $Y^3X^t$ with prescribed input shift zero and the continuation translated intact, the following are equivalent:
\begin{enumerate}
\item A negative placement exists.
\item Both signs admit placements with a common output.
\item There are powers of two $a,b\ge1$, possibly equal, such that
\[
                         |N-a-b|\le2.
\]
\end{enumerate}
In the affirmative case the full binary completion has template complexity two.
\end{theorem}
\begin{proof}
There are $N-1$ branches, three neutral vertices and $2N+1$ positions. In sign zero the last spine branch joins $2N+1$ by an even difference since some terminal must follow it in index order. Alternation and dyadic steps therefore force all branches to be odd. Position zero is neutral and its parent branch is at one. Write the branches as $2j+1$ with one omission $o$ from $0,\ldots,N-1$. The three long branches include $j=0$ and are consecutive at the end of the spine.

Put $H=2o+1$. The two remaining neutrals lie among $H-1,H,H+1$, since this is the only enlarged gap between branches or after the last branch. If both are even, their parent branches must be $H-2,H+2$. Otherwise the even neutral has parent $H\pm2$ and the odd one has parent at an even dyadic distance from $H$. Hence the two remaining long branches have scaled separation two or a power of two plus or minus one. If they are adjacent on the spine this separation must itself be dyadic, so it is one or two.

The virtual endpoint is $N$. If zero is the first of the three long branches in spine order, the last segment is $0,a,a+\delta,N$ with $a$ and $N-a-\delta$ powers of two and $|\delta|\in\{1,2\}$. If zero is the middle branch then $N$ is a sum of two powers, and if it is last then $N$ is itself a power. This proves necessity.

\paragraph{Normalizing the sum.}
Write $N=a+b+\delta$. We can impose the following sufficient side conditions by changing the representation.
\[
\begin{array}{c|ccccc}
\delta&2&-2&1&-1&0\\\hline
\text{condition}&\text{none}&a,b\ge4&a\ge2,\ b\ge4&a,b\ge4&a,b\ge8
\end{array}
\]
Indeed $4,5,6$ use $1+1+2,2+1+2,2+2+2$. For larger $N$, order the powers from smaller to larger. If the displayed conditions fail, $N$ is $Q+j$ for a power $Q$ and $-1\le j\le4$. For $j=-1,0,1$ use $Q/2+Q/2+j$ (for $j=0$ split the power $N$ equally, using $8=4+2+2$ separately). For $j=2$ use $Q/2+Q/2+2$, and for $j=3,4$ use $Q+(j-2)+2$.

\paragraph{Nonzero correction.}
In sign $p$ place branch $j$ at $2j+1+p$. Use row $(1+p,0,2-p)$ for zero and ordinary rows $(2j+1+p,2j+2-p)$ elsewhere, with each row listing the branch followed by its arm. Replace a short interval of rows as follows. Put $l=\min(a,a+\delta)$. Add $2s+1$ to every entry of the indicated list, where $s$ is the first replaced index. The lists specify arm assignments only.
\[
\begin{array}{c|c|c|c}
|\delta|&s&p=0&p=1\\\hline
2&l&(0,1,5),(4,2,3)&(1,2,0),(5,3,4)\\
1&l-1&(2,6,7),(0,1),(4,5,3)&(3,2,4),(7,6),(5,1,0)
\end{array}
\]
These replace three and four columns respectively. The side conditions ensure $s\ge1$ and that the interval fits. The two long branches are $l,l+|\delta|$. Direct inspection gives the alternating charges and dyadic arm differences.

List all surviving indices other than $a,a+\delta$ in decreasing order through zero, then append $a,a+\delta$ and join $N$. The omitted column and the two excluded indices together form three consecutive indices, giving a jump of four if crossed. For $|\delta|=2$ the missing triple is identical in both signs. For $|\delta|=1$ it can move by one, but the side conditions leave $N-1$ available in both signs. Thus the first indices agree.

\paragraph{Zero correction.}
Here $a,b\ge8$. We give different spine orders with the same first index. In sign zero use the preceding default rows, omit $a+1$, and replace rows $1,a$ by
\[
 (3,2a+3,2a+4),\qquad (2a+1,2a+2,2a).
\]
For $2\le j<a$ change the terminal to $2j$. Reverse the list
\[
 1,2,\ldots,a-1,\ a+3,a+2,\ a+4,\ldots,N-1
\]
and append $0,a$. In sign one omit $a-1$ and use $(2j+2,2j+1)$ except for the following rows:
\[
\begin{array}{c|cccc}
j&0&1&a+1&a\\\hline
\text{row}&(2,3)&(4,0,1)&(2a+4,2a,2a-1)&(2a+2,2a+1,2a+3).
\end{array}
\]
Reverse the list
\[
 1,0,2,\ldots,a-2,\ a+2,\ldots,N-1
\]
and append $a+1,a$. In both orders the initial scaled index is $N-1$ and the final join has scaled length $b$. The exceptional jumps in the lists have lengths two or four. The last three branches are precisely the long ones, with scaled steps $1,a$ or $a,1$. In sign zero the exceptional neutral indices are $0,2a+2,2a+3$, and in sign one they are $0,2a,2a+1$. Removing these leaves alternating branches and terminals, and every arm difference is dyadic. This proves sufficiency. Apply the full-core reduction.
\end{proof}

\begin{corollary}\label{cor:triple425}
The first failure is $t=23$. There are infinitely many failures, and the number of admissible $t\le T$ is of order $(\log T)^2$ as $T\to\infty$.
\end{corollary}
\begin{proof}
The sums $4,8,12,16,20,24$ cover $4$ through $26$ within distance two. The next larger sum after $24$ is $32$. For the upper bound count pairs of powers up to $T+6$ and allow five corrections. For the lower bound take two distinct powers between $2$ and $T/2$, whose sums are distinct by binary expansion. The resulting density is zero.
\end{proof}

These failures concern only the prescribed interface. Supplementary checks appear in \texttt{anc/binary425/check425.py}.

\subsection{Three long arms at arbitrary positions}

For fixed nonnegative integers $a,b,c$, write $A_{a,b,c}(T)$ for the number of integers $0\le d\le T$ such that
\[
                  X^aYX^bYX^cYX^d
\]
admits both signed placements with a common output, at input shift zero with the continuation translated intact. Read the word in prepending order. Put $N=a+b+c+d+4$, so the new interval has $2N+1$ positions.

\begin{theorem}[Sharp count for three separated long arms]\label{thm:count426}
For every fixed $a,b,c$,
\[
 A_{a,b,c}(T)=\Theta_{a,b,c}\big((\log T)^{a+c+2+\mathbf1_{\{b>0\}}}\big)
 \qquad(T\longrightarrow\infty).
\]
The same estimate holds if only a negative placement is required.
\end{theorem}
\begin{proof}
In the negative order the argument of Theorem~\ref{thm:triple425} up to the separation condition does not use adjacency of the long branches. Thus in scaled indices $j$ (actual position $2j+1$) one long branch occupies zero. The other two differ in absolute value by two or by a power of two plus or minus one. In particular, if adjacent on the spine they differ by one or two.

Write $u,v,w$ for the long indices in spine order from the root. The numbers of steps from $u$ to $v$, from $v$ to $w$ and from $w$ to the virtual endpoint $N$ are respectively $c+1,b+1,a+1$. Each signed step has $O(\log T)$ choices for large $T$. Put $L=\log T$. If $w=0$ the last segment gives $O(L^{a+1})$ choices for $N$. If $u=0$, there are $O(L^{c+1})$ choices for $v$, then $O(1)$ choices for $w-v$ when $b=0$ and $O(L)$ otherwise. If $v=0$ and $b=0$, $w$ is dyadic. If $v=0$ and $b>0$, first count $u$ by the $c+1$ steps to zero, then $w-u$ by the separation condition. Appending the last segment gives the required upper bound in all cases.

For the lower bound put $s=a+c+2+\mathbf1_{\{b>0\}}$. Choose $s$ distinct powers of two from
\[
       [16\cdot 2^b,\ T/(2s)]
\]
and list them in increasing order. Starting at zero take the first $c+1$ as positive steps to $v$. If $b=0$ put $w=v+2$. If $b>0$ use the next power $D$ and put $w=v+D+1$. Take the last $a+1$ powers as positive steps from $w$ to $N$. Thus $N$ is the sum of the chosen powers plus a fixed correction, two or one. By binary uniqueness the subsets give distinct $N$, and hence distinct $d$ in the required range for sufficiently large $T$. There are $\Theta_{a,b,c}(L^s)$ subsets.

Here are the two placements realizing each choice. Put branch $j$ at $2j+1+p$ for $p=0,1$, with row $(1+p,0,2-p)$ at zero. Use the ordinary terminal $2j+2-p$ for $1\le j<N$ outside $[v,w]$. Inside that interval use the assignment of Lemma~\ref{lem:unit419} translated by one actual position, with $x=v,h=w$ and separation $w-v$. Explicitly, the arms at $v,w$ are
\[
\begin{array}{c|cc}
p&v&w\\\hline
0&(2w-1,2w-2)&(2w,2w+2)\\
1&(2v+3,2v+1)&(2v+4,2v+5).
\end{array}
\]
Omit $w-1$ in sign zero and $v+1$ in sign one. The remaining interior branches have terminal $2j+3p$. These formulas also work when $w=v+2$, with no interior branch. They fill the interval with alternating signs and dyadic arm differences.

When $b=0$ jump directly from $v$ to $w$. Otherwise split $D$ into $b$ positive dyadic summands by repeated halving, each summand at least 16. In sign zero take a unit step first and then the summands, and in sign one take the summands and then a unit step. This avoids the omitted index and gives exactly $b$ interior branches in either sign.

To supply the remaining $d$ branches, start at zero and visit all unused, nonomitted indices of $[1,N-1]$, then reverse this path to obtain the prefix ending at zero. In the increasing traversal the excluded indices are isolated except for the triple $v,v+1,w$ when $b=0$, or the two pairs $v,v+1$ and $w-1,w$ when $b>0$. This description counts both used and omitted indices. A triple is crossed by a jump of four. For each pair $i,i+1$ replace the local increasing list by
\[
                        i-1,\ i+3,\ i+2,\ i+4.
\]
These jumps have lengths four, one and two. The step bounds ensure disjoint replacements with all indicated indices available. The traversal ends at $N-1$ in both signs. Indeed the last step to $N$ is at least 16. The missing column and the already specified $a+b+c+3$ branches leave $N-1-(a+b+c+3)=d$ branches, as required. Both orders give output $2N-1$. This proves the lower bound.
\end{proof}

Thus for every fixed choice of the three initial gaps the admissible final lengths form an infinite set of density zero. We next give an exact finite test, without assuming that the negative condition alone suffices.

\begin{proposition}[Exact common outputs for three long arms]\label{prop:outputs426}
For arbitrary $a,b,c,d\ge0$ the following procedure computes the entire set of common output shifts in $2^N N^{O(1)}$ time.
\end{proposition}
\begin{proof}
For each sign $p$, the branch meeting the continuation has an even join. For $p=0$ this follows from the terminal above the last branch, and for $p=1$ the continuation starts its join at $2N+2$, at least two beyond the greatest available position. By alternation the branch positions have common parity. In sign one position zero cannot be a branch. Thus in both signs the branch set has the form
\[
         R=\{2j+1+p:0\le j<N,\ j\ne o\}
\]
for one omission $o$. Enumerate $o$. In increasing order place one terminal in each internal gap, $p$ terminals before the first branch and $1-p$ after the last. Enumerate the choices by selecting the three neutral positions among the nonbranches and checking these gap counts.

Assign the three neutrals injectively to parent branches at dyadic distances, enumerating all such assignments. Denote the three parent indices by $J$. Match the neutrals and the branches without assigned neutrals to the terminals, allowing exactly dyadic differences. A perfect matching is necessary and sufficient for the arms, since these are precisely the vertices still requiring their terminal children. Retain $J$ on success. The enumeration and matching cost only a polynomial factor.

For each retained $J$ start at $i=N$ with the unused index set $U=[0,N-1]\setminus\{o\}$ and read toward the root. From state $(i,U)$ choose $j\in U$ with $|j-i|$ dyadic, requiring
\[
           j\in J\quad\Longleftrightarrow\quad
           N-1-|U|\in\{a,a+b+1,a+b+c+2\}.
\]
Pass to $(j,U\setminus\{j\})$. At $U=\varnothing$ record $2i+1$. These are exactly the outputs since the first step accounts for the join and every subsequent step accounts for one spine edge. The matching and spine choices interact only through $J$ for a fixed sign and omission. Take the union within each sign and intersect the two resulting sets. Memoization uses at most $(N+1)2^N$ states per retained case. This proves the claim.
\end{proof}

The implementation and supplementary checks are in \texttt{anc/binary426}. A successful test gives template complexity two for the full binary completion by the full-core reduction. A failed test concerns only the stipulated interface.

\subsection{An arbitrary odd number of long arms}

Fix $r\ge0$ and nonnegative integers $g_0,\ldots,g_{2r}$. Read
\[
 W_d=X^{g_0}Y X^{g_1}Y\cdots X^{g_{2r}}Y X^d
\]
in prepending order. Number the long branches $1,\ldots,2r+1$ in this order, so that $g_i$ for $i>0$ separates branches $i$ and $i+1$. Put
\[
 N=3r+1+d+\sum_{i=0}^{2r}g_i,\qquad
 H=r+\sum_{j=0}^r(g_{2j}+1),\qquad
 z=\#\{j:1\le j\le r,\ g_{2j-1}=0\}.
\]
The initial interval has $2N+1$ positions. As before the input shift is zero and the continuation is translated intact. Let $A(T)$ count integers $0\le d\le T$ admitting both signs with a common output, and $A_-(T)$ those admitting the negative order alone.

\begin{lemma}[Pairing forced by the negative order]\label{lem:odd427}
Write the negative branch positions as $2j+1$. One long branch has $j=0$. The remaining long branches can be paired so that each pair has scaled separation either two or $|P+e|$ for a power of two $P$ and $e\in\{-2,-1,1,2\}$. If two paired branches are consecutive on the spine their separation is at most four.
\end{lemma}
\begin{proof}
The parity and zero-position argument of Theorem~\ref{thm:single424} applies unchanged. In particular position zero is neutral and its parent is at one. Among $j=0,\ldots,N-1$ there are $r$ omissions. In a run of $k$ omitted indices the corresponding gap between branches, or after the last branch, has $2k+1$ positions, of which exactly one is terminal. Of the $k+1$ even positions at least $k$ are neutral. Each such neutral must be adjacent in index to its odd parent, so only the two extremes are possible. Hence $k\le2$.

For $k=1$, if both neutrals are even their parents have scaled separation two. Otherwise pair the odd neutral with the even one. For $k=2$ the two extreme even positions are neutral, the middle even position is terminal and the two odd positions are neutral. Pair each odd neutral to a distinct even one in this gap. In either mixed pair the even neutral's parent is just outside the gap. Its distance from the odd neutral is two or four in actual positions, since the odd neutral lies one or three steps from the extreme even position. The odd neutral's own parent is at twice a power of two from it. Thus the scaled parent separation is $|P+e|$ with $|e|\le2$. All parents are distinct since each long arm has exactly one neutral. If the separation is dyadic and exceeds four, it differs from any other power by at least four, which is impossible here. 
\end{proof}

\begin{theorem}[Odd-chain counting bounds]\label{thm:odd427}
With constants depending only on the fixed gaps and $r$,
\[
 (\log T)^{H-z}\ll A(T)\le A_-(T)\ll
                 (\log T)^{H-\lceil z/2\rceil}.
\]
In particular both sets are infinite and have density zero. For $z=0$ or $1$ both counts have exact order $(\log T)^{H-z}$.
\end{theorem}
\begin{proof}
For the upper bound use an auxiliary multigraph on the long branches and a virtual endpoint $E$ of scaled index $N$. Include an edge from $E$ to branch 1 of weight $g_0+1$ and edges $(2j,2j+1)$ of weight $g_{2j}+1$ for $1\le j\le r$. These represent segments of the spine, including the final join. Add the $r$ edges of Lemma~\ref{lem:odd427}, each of weight one. The total weight is $H$. The virtual endpoint and the branch at zero have degree one, all other vertices degree two. Thus a path connects these two endpoints and any remaining components are cycles.

Write $L=\log T$. An edge of weight $h$ permits $O(L^h)$ signed displacements, by counting its steps or using the lemma. There are only finitely many choices of the auxiliary graph for fixed $r$. We shorten the path to save powers of $L$. Mark the $z$ disjoint pairs $(2j-1,2j)$ with no intervening units. Each gives a direct dyadic step. A marked pair touching a cycle can be ignored: the number of such pairs is at most the number of cycle vertices, which is at most the discarded cycle weight.

Orient the path from $E$ to zero. At the first endpoint of a remaining marked pair, jump to its later endpoint and discard any other marked pairs whose first endpoint was skipped. Continue forwards. If the jump spans $l\ge2$ edges, its cost is one and it saves at least $l-1$. At most $l$ marks are accounted for, including the one used, since their first endpoints are distinct. Thus the saving is at least half their number. For $l=1$ the edge must be a pairing edge, since the spine segments in the graph join different pairs. Its displacement has only constantly many choices by the lemma, saving one. All replaced segments are edge-disjoint. The resulting total cost is at most $H-\lceil z/2\rceil$ by integrality. Its signed displacements determine $N$ and hence $d$, proving the upper bound.

For the lower bound set $s=H-z$ and choose $s$ distinct powers from
\[
 [16\cdot 2^{\max_i g_i},\, T/(2s)].
\]
Use them in increasing order. Start with long branch $2r+1$ at scaled index zero and proceed toward $E$. For $j=r,r-1,\ldots,1$ take $g_{2j}+1$ fresh powers as positive steps to branch $2j$ at index $v$. Put $b=g_{2j-1}$. If $b=0$ jump to branch $2j-1$ at $w=v+2$. Otherwise take one fresh power $D$, put $w=v+D+1$, and realize the $b+1$ steps between them as in Theorem~\ref{thm:count426}. Specifically split $D$ into $b$ powers by halving, with a unit step before them in sign zero and after them in sign one. Finish with $g_0+1$ fresh steps to $E$. Thus $N$ is the sum of the selected powers plus $r+z$. Distinct subsets give distinct $d$ in $[0,T]$ for sufficiently large $T$.

Use the zero row and ordinary columns of Theorem~\ref{thm:count426}, with its two-long-arm assignment independently on every $[v,w]$. Each such interval replaces complete columns, so the charge alternation is preserved. The intervals are disjoint and separated by at least 16. For the reversed prefix construction from zero the excluded positive indices are isolated except for a triple in each zero-gap interval and two pairs in each positive-gap interval. The same jump of four across a triple and the same local order $i-1,i+3,i+2,i+4$ around a pair $i,i+1$ therefore work simultaneously. There are $r$ omissions and $2r+1+\sum_i g_i$ specified branches, leaving precisely $d$ prefix branches. The output is $2N-1$ in both signs. The number of subsets is of order $(\log T)^s$, as claimed.
\end{proof}

For example with five long arms the counts have order $(\log T)^{5+g_0+g_2+g_4}$ if $g_1,g_3>0$. Exactly one of these gaps vanishing reduces the exponent by one. When both vanish the two bounds differ by one power of the logarithm.

\begin{proposition}[Exact output sets for odd chains]\label{prop:odd427}
The common output set of $W_d$ can be computed in $2^{O(N)}$ time, also when $r$ varies.
\end{proposition}
\begin{proof}
Use Proposition~\ref{prop:outputs426} with $r$ omitted indices, $2r+1$ neutral positions and a guessed subset of $2r+1$ long branches. In both signs the same parity argument applies. Check the terminal gap counts and use two perfect matchings on dyadic differences. The first matches the long branches to the neutrals. The second matches the neutrals and the short branches to the terminals. They can be chosen independently since every neutral receives one parent and one child. Thus no enumeration of permutations of the neutrals is necessary.

Run the same subset recursion starting with $N-r$ available indices, testing long membership at the positions of $Y$ in $W_d$ counted from zero. The sets of omissions, neutrals, long branches and unused indices each have at most $2^{2N+1}$ choices. All matching and per-state transition work is polynomial. Intersect the two signed output sets in the original units.
\end{proof}

Supplementary checks are provided in \texttt{anc/binary427}. The counting assertions concern the prescribed interface only.

\subsection{The exact logarithmic exponent for every odd chain}

Keep the notation of Theorem~\ref{thm:odd427}. Pair the first $2r$ occurrences of $Y$ consecutively in prepending order. Form a graph $F$ on those pair numbers $j$ for which $g_{2j-1}=0$. Join $j$ to $j+1$ when both are present and $g_{2j}=0$. Thus each edge represents four consecutive long arms. The components are paths, including isolated vertices. Write
\[
 \alpha=\sum_{C\text{ component of }F}\left\lceil |C|/2\right\rceil .
\]
This is the independence number of $F$. A maximum matching has size $z-\alpha$, by taking alternate edges on each path.

\begin{theorem}[Sharp count for every odd chain]\label{thm:sharp428}
For every fixed $r$ and fixed nonnegative gaps $g_0,\ldots,g_{2r}$,
\[
 \boxed{\displaystyle A(T)\asymp A_-(T)\asymp(\log T)^{H-\alpha}.}
\]
Here the input shift is zero and the continuation is translated intact.
\end{theorem}
\begin{proof}
\textit{Upper bound.}
Use the auxiliary multigraph in Theorem~\ref{thm:odd427}, with the same edge weights. Mark only the pairs belonging to a maximum independent set of $F$. No weight-one spine edge of the multigraph can have both endpoints marked: such an edge between long branches would link two selected consecutive pairs across a zero gap. The virtual endpoint is unmarked.

As before, charge marks touching cycles against the discarded cycle weights. Traverse the remaining path from the virtual endpoint to zero. At the first endpoint of an unprocessed mark jump to its second endpoint and account also for all marks whose first endpoint is skipped. The replaced segments are edge-disjoint. For a single edge the saving is one by Lemma~\ref{lem:odd427}. Suppose a jump spans $l\ge2$ edges of total weight $h$. The jump is a single dyadic step, so saves $h-1$ powers of $\log T$. There are at most $l$ marks to account for. If $h>l$ this suffices. If $h=l$ and there were $l$ marks, all $l$ vertices before the destination in this segment would be first endpoints, and the destination itself is marked. But the segment alternates pairing and spine edges, so contains a weight-one spine edge with both endpoints marked. This contradiction gives the required saving of at least one per selected mark. The displacement count is therefore $O((\log T)^{H-\alpha})$.

\textit{Four consecutive long branches.}
We give a replacement for two pairs corresponding to an edge of $F$. Choose powers $P,Q\ge16$, put $D=P+1+Q$, and use the following relative scaled spine indices in order toward the continuation:
\[
                         0,\quad P,\quad P+1,\quad D .
\]
Use columns $0,\ldots,D$, omitting branch indices $1,D-1$. The table gives the branch followed by its arm in relative actual positions. To start at scaled index $v$ in the full order add $2v+1$ to every entry.
\[
\begin{array}{c|cc}
j&p=0&p=1\\\hline
0&(0,1,2P+1)&(1,2,0)\\
P&(2P,2D-2,2D-3)&(2P+1,2D-1,2D-2)\\
P+1&(2P+2,2,3)&(2P+3,3,4)\\
D&(2D,2D-1,2D+1)&(2D+1,2D,2P+2)
\end{array}
\]
For $2\le j<P$ take the branch at $2j+p$ and its terminal one above. For $P+1<j\le D-2$ take the branch at $2j+p$ and its terminal one below.

Indeed, in sign zero the four neutrals are $1,2,2D-2,2D-1$. The terminals are precisely the odd positions other than $1,2D-1$. In sign one the neutrals are $2,3,2D-1,2D$, and the terminals are the even positions other than $2,2D$. Thus each sign exhausts the interval and alternates as required. The nonunit arm differences are among $2,2P,2Q$, and the scaled spine steps are $P,1,Q$. The deleted and used indices together form three separated pairs
\[
                 \{0,1\},\quad\{P,P+1\},\quad\{D-1,D\}.
\]

\textit{Combining the replacements.}
Fix a maximum matching of $F$. In the increasing construction of Theorem~\ref{thm:odd427}, for each matching edge use the four-branch assignment above instead of the two zero-gap pairs and the single intervening step. This uses two fresh powers in place of one. Every unmatched pair is handled exactly as before. Thus the number of fresh powers is
\[
               s=H-z+(z-\alpha)=H-\alpha .
\]
Choose them in increasing order from the same range $[16\cdot2^{\max_i g_i},T/(2s)]$. Each replacement changes the constant part of the displacement from four to one. Consequently $N$ is the sum of the chosen powers plus $r+z-3(z-\alpha)$. Distinct choices still give distinct admissible $d$ in $[0,T]$ for sufficiently large $T$.

Every replacement uses two omissions and four long branches. The connecting steps between distinct blocks are at least 16. Within a replacement the three excluded pairs are separated by at least 15 in their starting indices. Thus the reversed prefix construction of Theorem~\ref{thm:odd427} applies unchanged, with the local order $i-1,i+3,i+2,i+4$ around each excluded pair $i,i+1$. No two repairs interfere. The common output remains $2N-1$. Counting the subsets proves the lower bound.
\end{proof}

\begin{corollary}[Consecutive long arms]\label{cor:consecutive428}
For $Y^{2r+1}X^d$ the number of admissible $d\le T$ has order
\[
               (\log T)^{2r+1-\lceil r/2\rceil}
               =(\log T)^{1+\lfloor3r/2\rfloor}.
\]
In particular five consecutive long arms give exponent four.
\end{corollary}
\begin{proof}
All gaps vanish, so $F$ is a path on $r$ vertices, empty if $r=0$, and $H=2r+1$.
\end{proof}

For five long arms with $g_1=g_3=0$, the exponent is $4+g_0+g_4$ if $g_2=0$ and $3+g_0+g_2+g_4$ otherwise. Thus the location of zero gaps matters even after the total weight $H$ and their count $z$ are given. Supplementary checks appear in \texttt{anc/binary428}.

\subsection{Leading constants for fixed odd chains}

We retain the definitions of $A,A_-,H,\alpha$ in Theorem~\ref{thm:sharp428}. The final unit run may grow without bound. The following interval result allows us to remove that run from the decision problem for all sufficiently large lengths.

\begin{lemma}[Dyadic paths after bounded deletions]\label{lem:holes429}
For each $k\ge0$ there is an effective $n_0(k)$ such that, after deleting at most $k$ points from $[0,n-1]$ with $n\ge n_0(k)$, any two distinct surviving points can be joined by a Hamiltonian path with dyadic differences.
\end{lemma}
\begin{proof}
Put $B=5k+12$, $m=(4B+1)\,2^{k+2}$, $M=2^m$. Write the points as $Mq+i$ with column $0\le i<M$ and row $q$. Write $n=MQ+R$, $0\le R<M$. Require $Q\ge 2^{k+5}+m+10$. Rows $0,\ldots,Q-1$ are complete before deletion and row $Q$ may be partial. Within one column we may take any dyadic row step. At a common row we may change one bit of the column index.

Call the columns of the deletions and of the two prescribed ends special. There are at most $k+2$ of them. Partition their surviving points into disjoint path pieces as follows. We want the prescribed ends on separate pieces, each at an end, and all ends used to join pieces in complete rows.
For each surviving top point in row $Q$ of a special column use a separate piece through that point, with neighbors in two distinct available rows $Q-2^j$ of the same column, $0\le j\le k+4$. Avoid deletions and prescribed ends. At most $k+2$ choices are forbidden. If the top point is prescribed use just one such neighbor. Isolate any prescribed points in complete rows as singleton pieces. Partition the remainder in each special column into consecutive runs. If $h$ columns are special, there are at most $k+2h+2+h$ runs and at most $h+2$ other pieces, for a total at most $B$.

\paragraph{Connecting the pieces.}
Order the pieces arbitrarily with the two prescribed pieces first and last, suitably oriented. We need internally disjoint walks of column indices between consecutive pieces, using only nonspecial columns internally. By the pigeonhole principle at least $4B+1$ bit positions have identical patterns across the special columns. Allocate two private pairs of such bits to each connection. At each special column each pair is either $00$ or $11$.

To connect columns $i,j$, change each private pair in turn to $01$ by one bit flip. With these two pairs fixed, change every other differing bit to its target, processing the two bits of any other allocated pair consecutively. Finally restore the private pairs to their target values in reverse order. During the middle portion both private pairs are mixed and at most one other pair is mixed. In the initial and final portions with just one mixed pair, that pair is private. Thus no internal column is special or shared by different connections. For distinct $i,j$ no internal column repeats. The middle portion changes each differing nonprivate bit once, and if the private target bits differ from their initial values, so does an unallocated bit of identical pattern. For $i=j$ restore the pairs in the same order as they were set instead. The four flips then give three distinct internal columns.

Each connection has at least three internal columns. Cross from the first piece and into the second at their designated rows. For the intervening crossings choose complete rows so that entrance and exit in each internal column differ. Three available row values suffice by choosing successively and avoiding the final prescribed value at the last choice. Traverse each internal column completely by Lemma~\ref{lem:complete-dyadic-endpoints}. This makes a single path with the prescribed ends.

\paragraph{Adding unused columns.}
The graph of nonspecial columns under single bit flips is connected. Indeed deleting fewer than $m$ vertices from the $m$-cube leaves it connected. Induct by splitting into two halves. If each loses fewer than $m-1$ vertices, both remain connected and a matching edge survives. Otherwise one half is intact and every survivor in the other has its mate there. The one-dimensional case is immediate.

Grow a spanning forest of this graph rooted at the internal columns already used. For each child replace a distinct edge of its parent's internal traversal, with both rows complete, by a trip across to the child, a full traversal there between the same rows, and a trip back. Each internal traversal has at least $Q-3$ eligible edges since at most one row is partial, and has at most $m$ children. The interval endpoint lemma applies again. Working down the forest completes the path.
\end{proof}

\begin{theorem}[Rational leading constants]\label{thm:constant429}
For each fixed odd chain of Theorem~\ref{thm:sharp428}, put $s=H-\alpha$ and $L=\log_2 T$. There are effectively computable positive rational numbers $C,C_-$ such that
\[
 A(T)=C L^s+O(L^{s-1}),\qquad
 A_-(T)=C_- L^s+O(L^{s-1}).
\]
The following finite formula applies separately to each constant. In the deterministic binary automaton constructed below, trim states not on an accepting walk. For each accepting route $\rho$ with $s$ cyclic components, let $\ell_1,\ldots,\ell_s$ be their cycle lengths. Then the corresponding constant is
\[
                  \boxed{\displaystyle\frac1{s!}
             \sum_{\rho}\frac1{\ell_1\cdots\ell_s}.}
\]
A route records the transitions remaining after complete turns around each cycle are removed. Distinct bit labels count separately.
\end{theorem}
\begin{proof}
We first give a finite description of the admissible lengths. Work in nonnegative integers with addition, order and the predicate of being a power of two. All lists quantified in the following description have lengths bounded in terms of the fixed pattern, independently of $d$.

Use the columns of Proposition~\ref{prop:odd427}. Guess the $r$ omissions, the $2r+1$ neutral positions, and the ordered list of branch indices from the virtual endpoint $N$ back through the last $Y$ in prepending order, excluding $N$ itself. This list has length $m_0=2r+1+\sum_i g_i$. Enforce range, distinctness and disjointness as appropriate, and dyadic steps including the join. The $Y$ entries specify the long branches. The branch predicate on actual positions is $x=2j+1+p$ for a nonomitted $j<N$. The terminals are the remaining positions after branches and neutrals are excluded. Check alternation by requiring the correct first charge and opposite charges on successive nonneutral positions. Successiveness means there is no intervening nonneutral position. Match the long branches to the neutrals and the neutrals to distinct terminals by guessing the finitely many incidences and checking dyadic distances.

There are only boundedly many terminals of branch parity: at most $r+1$, by counting the available positions of that parity. Guess their partners among short branches if not already assigned, checking all distances and disjointness. Require all remaining terminals to have opposite parity to the branches. The remaining matching is now between short branches and terminals at distance one. On the set of remaining participants every maximal consecutive run must have even length, and this suffices by pairing consecutive positions. Indeed consecutive participants have opposite types. This condition uses only the stated language: quantify the two endpoints of each maximal run and require even length. Thus no variable-length matching is being quantified.

It remains to connect the $d$ unlisted branches. Keep the final index of the guessed list as one endpoint, deleting the omissions and all other listed indices from $[0,N-1]$. Only $k=r+m_0-1$ deletions were made. For sufficiently large $N$, Lemma~\ref{lem:holes429} gives a spanning path to any other remaining index. For two signs choose the same new endpoint outside both omitted and listed sets, possible for $N>2(r+m_0)$. This gives a common output. Hence the large-length test is just the conjunction of the two independent tests, or the negative test alone for $A_-$. For the finite initial range use Proposition~\ref{prop:odd427}. In particular one can use the large-length test alone when computing the leading coefficient.

\paragraph{Binary recognition.}
Read simultaneous binary expansions from the least significant end, allowing high zero padding. Addition uses a carry bit, comparison remembers the last unequal bits, and the power predicate tests for exactly one set bit. Boolean operations use products and complementation after determinization. For existential quantification guess the eliminated track, allowing further columns in which all retained tracks are zero. Equivalently mark states from which acceptance is reachable by such an extension. Subset determinization and complementation also give universal quantification. These constructions preserve the padded semantics. Finally keep only canonical expansions of positive $d$, whose last bit is one. The possible value zero changes the count by at most one. This constructs a finite deterministic automaton from the fixed gaps.

\paragraph{Counting routes.}
For words of length at most $n$ the number accepted is $\Theta(n^s)$ by Theorem~\ref{thm:sharp428}. Each cyclic strongly connected component of the trimmed automaton must be a simple directed cycle. Otherwise a vertex has two internal outgoing transitions with different labels. Return from each to the vertex and repeat the resulting walks to equalize lengths. Arbitrary concatenations, preceded and followed by fixed access and exit walks, give exponential growth, a contradiction.

There are finitely many routes since the graph of components is acyclic. Each accepting walk has a unique route and a nonnegative number of additional complete turns in each visited cycle. For a route of length $b$ with $j\ge1$ cycles, count vectors $u\ge0$ of integers with $\sum_i\ell_i u_i\le n-b$. The union of their half-open unit cubes contains the nonnegative real simplex with this bound and lies in the simplex with bound increased by $\sum_i\ell_i$. Taking volumes gives
\[
                \frac{n^j}{j!\prod_i\ell_i}+O(n^{j-1}).
\]
Acyclic routes contribute only boundedly many words. The maximum $j$ must therefore equal $s$, and summation gives the asserted positive rational coefficient. For arbitrary $T$, sandwich the count between complete binary lengths $\lfloor L\rfloor$ and $\lfloor L\rfloor+1$. This preserves the error term.
\end{proof}

The formula is effective but the general automaton can be very large. Two families admit direct evaluations.

\begin{corollary}[Explicit coefficients]\label{cor:values429}
For $X^kYX^d$ the common and negative constants agree and equal
\[
 C=\begin{cases}1&k=0,\\2^{k-1}/(k+1)!&k\ge1.\end{cases}
\]
For $Y^3X^d$ both constants are $5/2$.
\end{corollary}
\begin{proof}
For one long arm count $m=k+d+1$ in $[2^j,2^{j+1})$. By Theorem~\ref{thm:single424} the remainder has signed weight at most $k$. For $k=0$ there is exactly one choice per interval. For fixed $k\ge1$, distinct signed digits at $k$ nonadjacent exponents below $j$, with leading sign positive, give
$2^{k-1}\binom{j-k+1}{k}$ different remainders for large $j$. Indeed a nonadjacent expansion is unique: at an odd integer the low sign is determined modulo four, and at an even integer the low digit is zero. Strip the digit and halve. By Lemma~\ref{lem:digits424}, all other qualifying remainders have a representation with fewer digits, an adjacent pair or exponent $j$, contributing $O(j^{k-1})$ possibilities. Summing gives the coefficient. For three consecutive arms use Theorem~\ref{thm:triple425}. Distinct powers at least eight give distinct sums, multiples of eight, with disjoint five-point neighborhoods. Equal powers, small powers and truncation at the upper boundary affect only $O(L)$ terms. Thus the count is $5L^2/2+O(L)$.
\end{proof}

\subsection{The leading constant for five consecutive long arms}

\begin{theorem}[Seven leading patterns]\label{thm:five430}
For $Y^5X^d$ at input shift zero with the continuation translated intact, each of $A(T)$ and $A_-(T)$ equals
\[
                  \boxed{\displaystyle
                   \frac7{24}(\log_2 T)^4+O((\log T)^3)}.
\]
In fact, outside $O((\log T)^3)$ exceptional lengths up to $T$, the admissible values of $N=d+7$ are given by
\[
 N=w+z+\sigma y+\tau x+e,\qquad
 x<y<z<w,\quad \sigma,\tau,e\in\{-1,1\},
\]
where the four magnitudes are powers of two, $x\ge32$, successive ratios are at least eight, and the single excluded sign triple $(\sigma,\tau,e)$ is $(1,-1,1)$.
\end{theorem}
\begin{proof}
Use the scaled indices of Lemma~\ref{lem:odd427}. The five long branches end the spine, followed by the virtual index $N$. Call four powers separated if they satisfy the size and ratio conditions above. We repeatedly use two observations. First, among four powers at most $T+7$, nonseparated choices number $O((\log T)^3)$, since either one exponent is bounded or two differ by at most two. Second, a signed sum of at least two distinct members of a separated quadruple is farther than six from every signed power of two. Indeed, if the two largest magnitudes are $U,V$, the absolute contribution below $U$ lies between $6V/7$ and $8V/7$, with $V\le U/8$. The nearest other magnitudes to $U$ are $U/2,2U$.

\paragraph{Locating zero.}
In the negative order one of the five long indices is zero. If it is third or later, at most three signed steps determine $N$. If second, there are four steps from zero to $N$ and we may assume their magnitudes separated at the cost just stated. Among the three long branches after zero, two must be paired by Lemma~\ref{lem:odd427}. Their separation is a multiple of eight, impossible by that lemma.

Thus take the long indices in spine order to be $0,A,B,C,D$. At least one of the three steps between $A$ and $D$ has magnitude at most four, again by the pairing lemma. We may assume the other four steps, including the first and last, have separated magnitudes. In particular only one small step occurs. A pair spanning at least two large steps is impossible by the second observation and the pairing lemma. A pair spanning only large steps is also impossible by divisibility by eight. Both pairs therefore cross the small step, which must be the middle step. The outer pair $A,D$ is excluded, leaving the pairs $A,C$ and $B,D$. Write
\[
 B=A+P,\qquad C=B+e,\qquad D=C+Q,\qquad N=D+W,
\]
where $A,W>0$ and $A,|P|,|Q|,W$ are the four separated powers.

\paragraph{The two omissions.}
Two consecutive omissions would force long parents at the two outer boundaries of the enlarged gap, of scaled separation three. No two of $A,B,C,D$ have this separation, since the only small difference has dyadic magnitude. The two gaps are therefore separate. Each pair has large separation, so its gap has one neutral of either parity. The even neutral has parent immediately outside the gap, and the odd neutral at the omitted index has parent at a scaled dyadic distance. Consequently $|P+e|$ differs by one from a power of two. Since $|P|\ge32$ and $|e|\le4$, this forces $e=\pm1$. The omission for $A,C$ is $A+e$ or $C-e$, and the latter is occupied by $B$. Likewise the other omission is $D-e$, since $B+e=C$. 

Subtract one from the actual negative positions, so branches are at $2j$. The odd positions $2u+1$ with
\[
                    u=a=A+(e-1)/2,\qquad u=b=D-(e+1)/2
\]
are neutral. Between any two consecutive long indices $l<r$ in numerical order, the $r-l-1$ even positions strictly between their branches are all short branches or neutrals at omitted indices. Each must take an adjacent odd terminal. Hence at most one of $a,b$ can belong to $[l,r-1]$.

The two largest powers must occur positively: a negative step requires a larger positive magnitude both before and after it, since all intermediate indices lie strictly between zero and $N$ and smaller powers together with the correction cannot compensate it. Suppose the sole negative power is $-x$ and $e=1$. Then $P,Q$ have opposite signs, $A<D$, and $B,C$ are either both below $A$ or both above $D$. Thus $A,D$ are consecutive in numerical order among the long indices, yet both $A,D-1$ lie in $[A,D-1]$. This excludes the eighth pattern.

\paragraph{Simultaneous construction.}
For each remaining pattern use $W=w$ and the table below. The three entries in the final column are terminal indices $u$ (actual relative positions $2u+1$) for the neutral indices $-1,a,b$, respectively.
\[
\begin{array}{c|rrr|ccc}
 e&A&P&Q& t_0&t_a&t_b\\\hline
 1&x&y&z&0&B&D\\
-1&x&y&z&2x-1&B-1&D-1\\
 1&z&-y&-x&z-1&B&D\\
-1&z&-y&-x&0&B-1&D+2z\\
 1&z&x&-y&z-1&3z&B\\
-1&x&z&-y&2z-1&B-1&D-1\\
-1&z&y&-x&2z-1&B-1&D-1
\end{array}
\]
For sign $p$ subtract $1+p$ from the actual positions, so the relative interval is $[-1-p,2N-1-p]$. Use branch positions $2j$ for $0\le j<N$ except $A+e,D-e$. Give branches $0,A,B,C,D$ in scaled notation the respective relative neutral positions
\[
              -1,\quad 2a+1,\quad 2(D-e),\quad 2(A+e),\quad 2b+1.
\]
Their arm steps are dyadic. The three odd neutrals take the indicated terminals, since $t_0+1,|t_a-a|,|t_b-b|$ are powers of two by substitution. In sign one give the short branch at index $w-1$ terminal $-2$, a difference of $2w$.

Sort $0,A,B,C,D$ and append $N$ for sign zero or $w-1$ for sign one. In each resulting interval $[l,r-1]$ exactly one of $a,b,t_0,t_a,t_b$ occurs. To make the inequalities explicit, their increasing lists, in table order, are
\[
\begin{array}{c|ccccc}
1&t_0&a&t_a&b&t_b\\
2&a&t_0&t_a&t_b&b\\
3&b&t_b&t_a&t_0&a\\
4&t_0&b&t_a&a&t_b\\
5&b&t_0&a&t_b&t_a\\
6,7&a&t_b&b&t_a&t_0
\end{array}
\]
as follows from the factor-eight spacing. If the unique index is $h$, match each even position $2j$ for $l<j<r$ to $2j-1$ for $j\le h$ and to $2j+1$ otherwise. In sign one match the remaining branches $j\ge w$ to $2j-1$. This exhausts the terminal positions. In each omission gap the omitted even position and one adjacent odd position are neutral, leaving one terminal. Elsewhere the ordinary gaps have one terminal apiece. The initial and final positions give the required alternation in both signs.

Finally, out of zero traverse the unused nonomitted positive indices in increasing order, repairing the three excluded pairs $\{A,A+e\},\{B,C\},\{D,D-e\}$ as in Theorem~\ref{thm:sharp428}. The pairs are well separated from one another and the ends by the size and ratio assumptions. Reverse this traversal before following $0,A,B,C,D,N$. This gives exactly $d$ unit branches and common output $2N-1$.

\paragraph{Counting.}
The correction is determined modulo eight. After subtraction, the signed digits are nonadjacent and hence unique by the argument of Corollary~\ref{cor:values429}. Each pattern contributes $(\log_2 T)^4/24+O((\log T)^3)$ by choosing four exponents. Restricting $w$ to at most $T/2$ suffices for the lower count and $w\le2T$ suffices for the upper count. The discarded exponent ranges have bounded width. Summing the seven contributions proves the result.
\end{proof}

\subsection{The leading constant for seven consecutive long arms}

\begin{theorem}[Seven long arms]\label{thm:seven431}
For $Y^7X^d$ at input shift zero with the continuation translated intact, let $N=d+10$. For either $B=A$ or $B=A_-$ we have
\[
 \boxed{\displaystyle B(T)=\frac7{15}(\log_2 T)^5+O((\log T)^4).}
\]
More precisely, outside $O((\log T)^4)$ exceptions up to $T$, the admissible $N$ are exactly
\[
 N=x_5+x_4+\epsilon_3x_3+\epsilon_2x_2+\epsilon_1x_1+c,
 \qquad \epsilon_i\in\{-1,1\},\quad -3\le c\le3,
\]
with integral $c$ and powers of two $x_1\ge256$, $x_{i+1}\ge256x_i$. All 56 patterns occur.
\end{theorem}
\begin{proof}
Write $L=\log_2 T$. The upper bound uses only the negative order. The lower bound uses finite symbolic certificates for both signs.

\paragraph{Pair distances.}
In Lemma~\ref{lem:odd427}, when two consecutive indices are omitted, pair each extreme even neutral with its nearest odd neutral. This gives scaled separation $|P\pm1|$ with $P$ dyadic. Thus we can pair the six long branches other than zero with every separation either two or $|P\pm1|$. In particular no such separation is divisible by eight. A separation which is itself dyadic is one or two.

Follow the spine from the long branch at zero through the remaining long branches to the virtual endpoint $N$. All its steps are signed powers of two. Call a step small when its magnitude is at most 16. With at most four nonsmall steps the number of possible totals is $O(L^4)$. With five nonsmall steps we may discard totals for which their magnitudes fail the size or ratio conditions in the statement: one exponent is bounded or two differ by at most seven. For the remaining choices a sum of at least two of the five signed large terms cannot be within 33 of a signed power of two. Indeed the part below its largest term has magnitude between $254/255$ and $256/255$ times the second largest magnitude. This also bounds the sum away from zero.

If zero is third among the seven long branches, the four long branches after it contain a complete pair, forcing a small step and leaving at most four nonsmall steps. Later occurrences are immediate. If zero is second, the five subsequent branches contain at least two complete pairs. We need only consider one small step. Every complete pair among these branches must span it. No pair can also span two large steps. At least one pair must span a large step as well as the small one, forcing the small step to have magnitude one by the separation condition. The correction is therefore allowed.

\paragraph{Excluding six large steps.}
Suppose zero is first. There must be a small step. If there is only one, all three pairs cross it, so it separates the six long branches after zero into two groups of three. We may suppose that among the six nonsmall exponents there is at most one unordered pair differing by at most seven. Two such relations leave at most four free exponents, even if the relations share an exponent. Opposite equal terms also leave only four terms in the total apart from the small correction.

The large terms within each paired span must sum to zero or a signed power of two: their sum is divisible by 32 and is within 17 of zero or a signed power by the separation condition and the small step. A nonzero multiple of 32 within 17 of a power smaller than 32 can only have magnitude 32. Group the possible close pair together if both terms occur. Its nonzero sum has magnitude between half and twice its larger magnitude. Any sum involving two or more groups cannot be zero or a signed power. Indeed if the leading group is a singleton, the smaller groups have nonzero sum of magnitude less than half the leading magnitude. If the leading group is a close pair, the smaller groups have nonzero sum of magnitude less than half its smaller member. The leading group is an integer multiple of that member, so the perturbation cannot give a power of two (its magnitude remains above half the smaller member).

Consequently each span contains at most two large steps, and a span with two must use the unique close pair. But the leftmost and rightmost branches each require at least two large steps to cross the middle cut. With exactly two, these are the two steps on the left and the two on the right respectively. They cannot both be the unique close pair.

\paragraph{Two small steps.}
It remains to treat five large steps with zero first. Number the six subsequent branches $0,\ldots,5$ locally, and the seven steps $0,\ldots,6$, so step $i$ enters local branch $i$ for $i<6$. Each paired span must contain a small step and at most one large step. The only possibilities are
\[
\begin{array}{c|c}
 \text{small steps}&\text{pairs}\\\hline
 1,4&01,\ 24,\ 35\\
 2,4&02,\ 14,\ 35\\
 2,5&02,\ 13,\ 45
\end{array}
\]
Here $ij$ denotes a pair. For verification take the 21 two-element step sets $S$ and 15 pairings, retaining a row precisely when each $i<j$ paired satisfies $|S\cap(i,j]|\ge\max(1,j-i-1)$. In the middle row the outer two pairs force each small step to be a signed unit. The middle pair then has a large step corrected by zero or by two in absolute value, impossible. In the other rows the isolated paired step has magnitude one or two, and the other small step has magnitude one. Thus $|c|\le3$. In all cases giving five separated magnitudes, the two largest must be positive. A negative step needs a larger positive term both before and after it, since every internal index lies strictly between zero and $N$ and the smaller terms and corrections cannot compensate it.

\paragraph{Symbolic witnesses.}
The files \texttt{rows.txt} and \texttt{verify431.py} in \texttt{anc/binary431} certify the converse. We give the decoding and the reason the checks apply uniformly. Each row starts with $\epsilon_1,\epsilon_2,\epsilon_3,c$. Its remaining fields are integer coefficient vectors in the basis $(1,x_1,\ldots,x_5)$. All coefficients have absolute value at most six. Comparison from the highest coordinate down is exact because the sum of the lower terms of a difference has magnitude at most $12/255$ times the highest differing scale. To certify a dyadic difference the verifier requires a single nonzero coefficient of dyadic absolute value.

The first six vectors give the long indices after zero, in spine order. Write $J$ for these six indices together with zero and $S=x_5-1$. All six are distinct and strictly between zero and $S<N$. The verifier checks every spine step through the join to $N$. The next nine vectors are three triples $(m,o,b)$ pairing these six indices. Each omission $o$ is adjacent to $m$ and at dyadic distance from $b$. Omissions are distinct, nonadjacent, strictly between zero and $S$, and outside $J$.

For sign $p$ subtract $1+p$ from the actual positions and take branches at $2j$ for $0\le j<N$ except for the omissions. Give the zero branch neutral $-1$. For each triple put $u=\min(m,o)$ and give branches $m,b$ the relative neutrals $2u+1,2o$ respectively. The last four vectors specify terminal indices $t$ for the odd neutrals $2v+1$, in the order $v=-1$ followed by the three $u$'s. Each $|t-v|$ is dyadic. The seven indices consisting of the three $u$'s and four $t$'s are distinct and occupy exactly one place in each half-open interval cut out by sorting $J$ and appending $S$.

For sign zero replace this last boundary $S$ by $N$. For sign one give the short branch $S$ terminal $-2$, a difference of $2x_5$, and match $2j$ to $2j-1$ for $S<j<N$. In each half-open interval $[l,r)$ with distinguished index $h$, match $2j$ for $l<j<r$ to $2j-1$ when $j\le h$ and to $2j+1$ otherwise. This assigns all remaining terminals to short branches or even neutrals. Exactly one terminal survives in each enlarged gap, since the omitted even position and one adjacent odd position are neutral. The ordinary gaps and the two boundaries give the required alternation in both signs.

Finally exclude the three omissions and the six nonzero long indices from $[0,N-1]$. The verifier checks that these nine indices form three consecutive pairs and one consecutive triple, in some order, with distances at least 16 between runs and from the endpoints $0,N$. Starting at zero, visit the remaining indices in increasing order, jumping four over the triple. For each excluded pair $i,i+1$, replace the local increasing list by $i-1,i+3,i+2,i+4$. The jumps are four, one and two, and the replacements are disjoint. Reverse this traversal from $N-1$ to zero to supply the $d=N-10$ unit branches before zero in spine order. Both signs have common output $2N-1$.

\paragraph{Counting distinct totals.}
Reduction modulo eight determines $c$. The remaining signed digits are nonadjacent and unique as in Corollary~\ref{cor:values429}. Each of the $8\cdot7$ patterns gives $L^5/5!+O(L^4)$ choices, since the fixed minimum exponent and spacing cost only $O(L^4)$ tuples. One may impose $x_5\le T/2$ for the lower count and $x_5\le2T$ for the upper count. Thus the coefficient is $56/120=7/15$.
\end{proof}

\subsection{The leading constant for nine consecutive long arms}

\begin{theorem}[Nine long arms]\label{thm:nine432}
For $Y^9X^d$ with prescribed input shift zero and intact translated continuation, put $N=d+13$. For $B=A$ and for $B=A_-$,
\[
 \boxed{\displaystyle B(T)=\frac{13}{720}(\log_2 T)^7+
 O((\log T)^6).}
\]
More precisely, up to $O((\log T)^6)$ exceptional lengths through $T$, the admissible values of $N$ have the form
\[
 N=x_7+x_6+\sum_{i=1}^5\epsilon_i x_i+c,
 \qquad \epsilon_i\in\{-1,1\},\quad c\in\{-2,0,2\},
\]
where the powers of two satisfy $x_1\ge256$ and $x_{i+1}\ge256x_i$. Of the 96 choices of signs and correction, precisely five are excluded. In order of \emph{increasing} magnitude they are
\[
\begin{array}{c|r}
(\epsilon_1,\ldots,\epsilon_5)&c\\\hline
(-,-,-,-,-)&2\\
(-,-,-,-,+)&2\\
(-,-,-,+,+)&2\\
(-,+,+,+,+)&2\\
(+,+,+,+,+)&-2
\end{array}
\]
\end{theorem}
\begin{proof}
We give a computer-assisted proof. Write $L=\log_2 T$. We first reduce the possible negative orders to a fixed configuration. Use the strengthened pairing at the start of Theorem~\ref{thm:seven431}: apart from the long branch at scaled index zero, the eight long branches pair with separation two or $|P\pm1|$ for a power of two $P$.

\paragraph{The large steps.}
Read from the branch at zero toward the virtual endpoint $N$. There are at most nine signed dyadic steps and every actual branch on this segment is long. Call a step small if its magnitude is at most 16. Totals with at most six large steps contribute $O(L^6)$. For exactly seven large steps we may assume separated magnitudes as in the statement, since a bounded exponent or a pair within seven exponent positions costs one free exponent. The sum of two or more of these large steps has distance greater than 33 from zero and from every signed power, by the same largest-term estimate as in Theorem~\ref{thm:seven431}. Hence a span between paired branches lying on this segment contains at most one large step. It must also contain a small step by divisibility by eight.

If zero is third among the nine long branches, six follow it, so at least two pairs lie entirely after zero. Thus one step must be small. Later positions of zero give at most six steps in total. If zero is second, at least three pairs lie entirely after it. With seven large steps the three spans must cross the sole small step, yet at most two disjoint pairs can do so with at most one large step each: on either side only the nearest two vertices can participate. Eight large steps would leave no small step.

Suppose now zero is first. Nine large steps are impossible. With eight large steps the four pairs must all cross the unique small step, which therefore separates the eight branches into two groups of four. The first branch after zero is paired across at least three large steps. We detail why this costs a further exponent. Discard totals for which two distinct unordered pairs of large exponents differ by at most seven. These two restrictions leave at most six free exponents, including when the pairs overlap. Opposite equal terms cancel and also give only $O(L^6)$ totals. In the remaining case the large steps in that span sum to zero or a signed power, since their sum is divisible by 32 and is within 17 of zero or a signed power. But grouping the unique possible close pair together leaves at least two separated groups. As in the six-large-step argument of Theorem~\ref{thm:seven431}, the leading group dominates and the remaining groups have nonzero sum of magnitude less than half the smallest magnitude in the leading group. A nonzero integer multiple of this smallest magnitude cannot be perturbed by that amount to zero or a signed power. This excludes the case.

\paragraph{The unique pairing pattern.}
Number the eight branches after zero locally from 0 through 7 and the steps from 0 through 8, with step $i$ entering branch $i$ for $i<8$. Exactly two steps are small. For a pair $i<j$ their index set $S$ must satisfy
\[
 |S\cap(i,j]|\ge\max(1,j-i-1).
\]
Testing the $\binom92$ sets and $105$ perfect matchings leaves only
\[
 S=\{2,6\},\qquad (0,2),(1,3),(4,6),(5,7).
\]
Each paired span now has one large and one small step, forcing the latter to have magnitude one. Write the two small steps as $e,f$ and $c=e+f$. The two largest terms must be positive: any negative large step needs a larger positive term both before and after it, since the smaller magnitudes together with the corrections cannot compensate it and every internal index lies strictly between zero and $N$.

\paragraph{The five exclusions.}
Write $J_0,\ldots,J_7$ for the scaled indices of the eight branches in spine order. Two omissions cannot be consecutive since this would require long parents at separation three, whereas any two long indices differ by one or by more than three. For either group of four indices $A,B,C,D$ in spine order, put $u=C-B$ (equal to $e$ or $f$). As in Theorem~\ref{thm:five430}, the omissions are forced to be $A+u,D-u$: the alternatives $C-u,B+u$ are occupied. Indeed the paired distances are large, so each omitted column has one neutral of each parity and the hole must be adjacent in scaled indices to one parent and at dyadic distance from the other.

In relative negative positions, subtracting one from the actual indices, the odd neutrals from this group are $2h+1$ with
\[
                  h=A+(u-1)/2,\quad D-(u+1)/2.
\]
Sort $0,J_0,\ldots,J_7,N$. Each half-open interval between successive entries can contain at most one of the four values $h$. For $[l,r)$ the $r-l-1$ interior even positions are short branches or even neutrals requiring adjacent odd terminals from the $r-l$ available odd positions.

For the five keys in the theorem $e=f=c/2$. Permute the seven signed powers, insert $e,f$ at step indices 2 and 6, and form partial sums. Keep only orders with all eight intermediate sums strictly between zero and $N$. The numbers retained in the displayed row order are
\[
                  240,\quad720,\quad1440,\quad3600,\quad5040.
\]
Every retained order violates the interval condition. These tests and the pairing enumeration are implemented in \texttt{anc/binary432/verify432.py}. They use exact comparison of coefficient vectors, not a choice of sample exponents.

\paragraph{Certifying the other 91 patterns.}
The same verifier checks \texttt{rows.txt}. After the five signs and $c$, every field is a coefficient vector in the basis $(1,x_1,\ldots,x_7)$. Coefficients have magnitude at most six. Comparing from the highest coordinate is exact since all lower terms in a difference contribute at most $12/255$ of the highest differing scale. All certified dyadic differences have a single nonzero coefficient of dyadic magnitude.

The first eight vectors specify $J_0,\ldots,J_7$. Together with zero they form a set $J$ of nine indices below $S'=x_7-1<N$. All spine steps from zero through the list to $N$ are checked. Four triples $(m,o,b)$ follow. Their $m,b$ partition the eight indices and $o$ specifies a distinct omission strictly between zero and $S'$, outside $J$, with $|m-o|=1$ and $|b-o|$ dyadic.

For sign $p$ use positions relative to $1+p$. Place branches at $2j$ for $0\le j<N$ outside the omissions. Give branch zero neutral $-1$ and for each triple give branches $m,b$ the neutrals $2v+1,2o$ respectively, where $v=\min(m,o)$. The last five vectors specify terminal indices $t$ for the odd neutrals $2v+1$, taking $v=-1$ first and then the four triples in order. Each $|t-v|$ is dyadic. The four nonnegative $v$'s and five $t$'s are distinct and occupy exactly one place in each interval cut out by sorting $J$ and appending $S'$.

For sign zero extend the last interval to $N$. For sign one match $2S'$ to $-2$ and $2j$ to $2j-1$ for $S'<j<N$. Within each interval $[l,r)$ with distinguished index $h$, send $2j$ for $l<j<r$ to $2j-1$ if $j\le h$ and to $2j+1$ otherwise. As in Theorem~\ref{thm:seven431}, this assigns every remaining terminal exactly once and gives the required alternation.

The four omissions and the eight specified nonzero branches form six runs of length two, separated by at least 16 from one another and from $0,N$. Traverse the remaining indices from zero in increasing order, using $i-1,i+3,i+2,i+4$ around each excluded pair $i,i+1$. Reverse this traversal to supply the $N-13=d$ unit branches before zero. Both signs give output $2N-1$.

Finally $N$ modulo eight determines $c$, and nonadjacent signed digits uniquely determine the other terms. As before, restricting $x_7$ to $T/2$ suffices for the lower count and using $2T$ suffices for the upper count. Each pattern contributes $L^7/7!+O(L^6)$. The coefficient is $91/7!=13/720$.
\end{proof}

\subsection{The leading constant for eleven consecutive long arms}

\begin{theorem}[Eleven long arms]\label{thm:eleven433}
For $Y^{11}X^d$ at input shift zero with the continuation translated intact, put $N=d+16$. For either $B=A$ or $B=A_-$,
\[
 \boxed{\displaystyle B(T)=\frac{143}{10080}(\log_2 T)^8+
 O((\log T)^7).}
\]
Apart from $O((\log T)^7)$ exceptions up to $T$, the admissible lengths are given by
\[
 N=x_8+x_7+\sum_{i=1}^{6}\epsilon_i x_i+c,\qquad
 \epsilon_i\in\{-1,1\},\qquad c\in[-4,4]\cap\mathbb Z,
\]
with powers of two $x_1\ge256$, $x_{i+1}\ge256x_i$. Of the 576 keys $(\epsilon_1,\ldots,\epsilon_6,c)$, exactly four are excluded. In order of increasing magnitude the exclusions are
\[
\begin{array}{c|r}
(\epsilon_1,\ldots,\epsilon_6)&c\\\hline
(-,-,-,-,-,-)&3\\
(-,-,-,-,-,+)&3\\
(-,-,-,-,+,+)&3\\
(+,+,+,+,+,+)&-3
\end{array}
\]
\end{theorem}
\begin{proof}
We use the negative order for necessity and symbolic certificates for sufficiency. All finite tests below are in \texttt{anc/binary433/verify433.py}. As in Theorem~\ref{thm:seven431}, one long branch is at scaled index zero and the other ten can be paired with each separation either two or $|P\pm1|$ for a power of two $P$.

\paragraph{Grouping powers and allowing cancellation.}
Put $L=\log_2 T$. Suppose $m$ long branches follow zero toward the continuation. There are $m+1$ signed steps from zero to the virtual endpoint $N$. Number the branches after zero locally from 0 through $m-1$, with step $i$ entering branch $i$ and step $m$ giving the join. At least $m-5$ pairs lie wholly among these branches because only $10-m$ branches precede zero.

Sort the step exponents with an additional marker at exponent zero. Separate consecutive groups at gaps of at least eight. Call the steps in the marker group small and all others large. An active group is a nonmarker group whose signed sum is nonzero. If there are at most seven active groups then there are only $O(L^7)$ possible totals. Indeed within any group the exponent offsets from its minimum are bounded by $77$, the marker group contributes only boundedly many values, and inactive groups contribute zero regardless of their scales. Only the active minima need to be counted. We may thus assume at least eight active groups.

Consider the span of steps between two paired branches after zero. It contains a small step, since otherwise the distance would be divisible by 256. Moreover at most one nonmarker group has nonzero sum within the span. To see this, suppose two or more contribute and let $U$ be the smallest power in the highest contributing group. Its contribution is a nonzero multiple of $U$. The lower contributions have nonzero sum: the highest among them contributes at least its own minimum power in magnitude, and all terms below it have total magnitude at most $11/256$ times that minimum power. In particular the sum of the lower contributions is farther than two from zero, since the second contributing nonmarker group has minimum power at least 256. It is also at most $11U/256$ in magnitude. The resulting displacement therefore has magnitude greater than two and cannot lie within one of a signed power. Indeed any such nearby power would have magnitude greater than $U/2$ and would be a multiple of $U$.

Let $k$ be the number of small steps. We have $m\ge7$ and $1\le k\le m-7$. If $k=1$ all internal pairs cross this step. Among $m-5$ pairs some span contains at least $m-6$ large steps, since its left endpoint is at least that many steps before the cut. At most six large steps lie outside it. Every active group except possibly one must have a step outside this span, a contradiction. Thus only $(m,k)=(9,2),(10,2),(10,3)$ remain.

\paragraph{Enumerating the spans.}
For $(10,2)$ there are nine large steps. They are in distinct groups except possibly two in the same group. No group can sum to zero, since this would leave at most seven active groups. Consequently a paired span contains at most one large step, unless its large steps are exactly the two in the repeated group. For the other two cases the eight large steps belong to distinct groups and each span contains at most one of them.

Here is the full finite rule. Choose $k$ small indices from $0,\ldots,m$. For $(10,2)$ designate any two large indices as the possible repeated group, which also covers the case of no repetition. Enumerate $m-5$ disjoint pairs on $0,\ldots,m-1$, testing the preceding restrictions on $(i,j]$ for each pair $i<j$, including the requirement that it meets the small set. There is no solution for $(10,2)$. For the other cases the surviving small sets are
\[
\begin{array}{c|l}
(9,2)&(2,6),\ (2,7),\ (3,7)\\
(10,3)&(1,4,8),\ (2,4,8),\ (2,5,8),\ (2,6,8),\ (2,6,9).
\end{array}
\]
There is one matching per row entry. Each small step occurs alone among the small steps of some span. A span with one large step requires a signed small sum of $1$ or $-1$, since the total magnitude of the small terms is at most $11/256$ times the large step. A span without a large step here consists of just one step, of magnitude one or two. Thus each small step is bounded by two. Checking the signs removes $(2,4,8)$ and $(2,6,8)$, where the required signed unit cannot be obtained by adding two signed units. For $m=9$ both steps have magnitude one. For $m=10$ the surviving matchings consist of two groups of four and one group of two in the three possible orders. In each four the first branch pairs with the third and the second with the fourth, with a unit step in the middle. The isolated pair has step of magnitude one or two.

Consequently $|c|\le4$. The two largest powers must both have positive sign since a negative large step needs a larger positive term on each side, by the strict interior bounds on partial sums. This gives the 576 keys in the statement.

\paragraph{The four exclusions.}
For $c=\pm3$ we must have $m=10$ with all three small steps equal to $e=c/3$. These unit steps are isolated from each other. Thus no two long indices have distance three, excluding consecutive omissions as in Theorem~\ref{thm:nine432}. Work in relative negative positions with branch $j$ at $2j$. For each group of four $A,B,C,D$ in spine order, the two forced odd neutrals $2h+1$ have indices
\[
                   h=A+(e-1)/2,\quad D-(e+1)/2 .
\]
For the remaining pair $U,V$, its separation is one. Its omission must be immediately outside the pair: one parent is next to the omission in scaled indices, and the other is at distance two from it. This gives $h=\min(U,V)-1$ or $\max(U,V)$.

For each excluded key, permute the eight signed powers and insert $e$ at each of the three specified step indices for each surviving small set. Retain only orders with all ten intermediate sums strictly between zero and $N$. In the order of the theorem the counts are
\[
                  4320,\qquad12960,\qquad25920,\qquad120960 .
\]
For both choices of the fifth $h$, two of the five indices occupy the same half-open interval between successive sorted long indices, with $N$ appended. This contradicts the terminal count of Theorem~\ref{thm:nine432}. The verifier compares partial sums as coefficient vectors in decreasing scale order, so the exclusions apply to every separated choice.

\paragraph{The 572 constructions.}
Use \texttt{rows.txt} with the decoding of Theorem~\ref{thm:nine432}. After the six signs and the correction, the fields are coefficient vectors in the basis $(1,x_1,\ldots,x_8)$. Each coefficient has magnitude at most eight, so the lower terms of a difference contribute at most $16/255$ times the highest differing scale. Dyadic differences are certified by a single nonzero coefficient of dyadic magnitude.

The first ten vectors specify the long indices after zero, all distinct and strictly between zero and $S=x_8-1$. Include zero in their set $J$. The verifier checks the spine through these indices to $N$. Five triples $(u,o,b)$ partition the ten nonzero indices into pairs $u,b$ and specify distinct nonadjacent omissions $o$ outside $J$ and strictly between zero and $S$. The differences $|u-o|=1$ and $|b-o|$ dyadic prescribe the arm assignments. In actual positions relative to $1+p$, use branches $2j$ except at omissions. Give branch zero neutral $-1$ and the branches $u,b$ neutrals $2v+1,2o$ respectively, where $v=\min(u,o)$. The six final vectors give terminal indices $t$ for the odd neutrals $2v+1$, starting with $v=-1$. The differences $|v-t|$ are dyadic. The five nonnegative $v$'s and six $t$'s occupy exactly one place apiece in the eleven half-open intervals determined by sorting $J$ and appending $S$.

Complete the terminal assignment as in Theorem~\ref{thm:nine432}. In sign zero extend the last interval to $N$. In sign one match $2S$ to $-2$ and $2j$ to $2j-1$ for $S<j<N$. In an interval $[l,r)$ with distinguished index $h$, match $2j$ for $l<j<r$ to $2j-1$ for $j\le h$ and $2j+1$ otherwise. This gives the required alternating signs.

The excluded positive indices for the initial traversal form six pairs and one triple, separated by at least 16 from each other and from $0,N$. From zero traverse the remaining indices in increasing order, jumping four across the triple and using $i-1,i+3,i+2,i+4$ at each missing pair $i,i+1$. Reverse to supply $N-16=d$ unit branches before zero. Both signs give output $2N-1$.

Finally $N$ modulo 16 determines $c$, and the remaining nonadjacent signed digits are unique. Choosing eight separated exponents gives $L^8/8!+O(L^7)$ totals per key, using $x_8\le T/2$ below and $x_8\le2T$ above. Thus the coefficient is $572/8!=143/10080$.
\end{proof}

\subsection{The leading constant for thirteen consecutive long arms}
\begin{theorem}[Thirteen long arms]\label{thm:thirteen434}
For $Y^{13}X^d$ at input shift zero with intact translated continuation, put $N=d+19$. For both $B=A$ and $B=A_-$,
\[
 \boxed{\displaystyle B(T)=\frac{11}{40320}(\log_2 T)^{10}+O((\log T)^9).}
\]
\end{theorem}
\begin{proof}
Write $L=\log_2 T$. We retain the notation and grouping of Theorem~\ref{thm:eleven433}, with twelve long branches besides zero in the negative order. There are now at most thirteen steps, so the same dominance estimates hold with $13/256$ in place of $11/256$ and the within-group offset bound is $91$. At most nine active groups contribute only $O(L^9)$ totals. Otherwise, if $m$ branches follow zero and $k$ steps are small, at least $m-6$ pairs are internal, each spanning a small step and at most one nonmarker group of nonzero span sum. Hence $m\ge9$ and $1\le k\le m-9$. For $k=1$ the leftmost paired branch starts a span crossing the unique small step with at least $m-7$ large steps. At most seven large steps lie outside, giving at most eight active groups.

For $(m,k)=(11,2),(12,3)$ the ten large steps must be in distinct groups. For $(12,2)$ the eleven large steps allow at most one repeated group of two, which cannot cancel. Enumerate the small sets and disjoint pairs on $0,\ldots,m-1$ as in Theorem~\ref{thm:eleven433}, now choosing $m-6$ pairs. Require each $(i,j]$ to meet the small set and contain at most one large step except that it may contain the repeated pair as its only large steps. The first and third cases in the order just listed give no matchings. For $(12,3)$ the unique solution has small indices $2,6,10$ and pairs $(4i,4i+2),(4i+1,4i+3)$ for $0\le i<3$. These finite tests are included in \texttt{anc/binary434/verify434.py}.

Each small step is thus a signed unit by its paired span. The two largest powers again have positive signs by the interior bounds on partial sums. Consequently
\[
 N=x_{10}+x_9+\sum_{i=1}^8\epsilon_i x_i+c,\qquad
 \epsilon_i=\pm1,\quad c\in\{-3,-1,1,3\},
\]
where $x_1\ge256$ and $x_{i+1}\ge256x_i$ are powers of two.

\paragraph{Necessity.}
The verifier takes the complement of the certified keys among these $1024$ choices. It has 25 keys with $c=3$ and nine with $c=-3$. For each of them the three units are all $e=c/3$. As in Theorem~\ref{thm:nine432}, no long indices differ by three, so omissions cannot be consecutive. Each successive four $A,B,C,D$ forces odd neutral indices $A+(e-1)/2,D-(e+1)/2$. These six indices must occupy different half-open intervals between successive sorted long indices including zero and appending $N$.

The program \texttt{exclude.cpp} permutes the ten signed powers, inserts the three units and keeps orders with all twelve interior sums strictly between zero and $N$. Across the 34 keys there are $34\,923\,840$ such orders and none passes this interval test. For exact comparisons the program encodes $x_i$ by $32^i$. In every difference of compared expressions the constant has magnitude at most five and the other coefficients have magnitude at most one. Thus the highest differing coefficient decides the sign both in this encoding and at every allowed scale. All encoded quantities have magnitude below $2^{52}$.

\paragraph{Sufficiency.}
The file \texttt{rows.txt} uses the certificate format of Theorem~\ref{thm:eleven433}, now with eight signs and $c$, twelve successive nonzero long indices, six triples $(u,o,b)$ and seven terminal indices in the basis $(1,x_1,\ldots,x_{10})$. The same coefficient bound eight and comparison argument apply. The verifier checks the spine from zero to $N$, the partition into pairs, distinct nonadjacent omissions, all arm differences and the interval assignments. The eighteen excluded positive indices form nine separated pairs with gaps at least 16 from other pairs and the endpoints. Thus the same reversed traversal supplies $N-19$ unit branches.

For clarity let $J$ be the thirteen long indices including zero. For sign zero sort $J\cup\{N\}$. For sign one sort $J\cup\{S\}$ where $S+1$ is a power of two and $0<S<N$ is neither long nor omitted. Match $2S$ to $-2$ in this latter case. Each successive interval has exactly one distinguished index among the six $\min(u,o)$ and seven terminal indices. Use the adjacent assignments of Theorem~\ref{thm:eleven433} on these intervals. Beyond the last sorted index match each remaining $2j$ with $2j-1$ for $j<N$. This works even when $S$ is interior to the range of $J$, since $2S$ has already been assigned and the final interval beyond $\max J$ then needs no distinguished index. The neutral and terminal assignments therefore give the required alternation and output $2N-1$.

For 989 keys a common row works with $S=x_{10}-1>\max J$, extending the last interval to $N$ for sign zero. For $(+,+,+,+,+,+,-,-)$ and $c=-3$ the final two rows give separate orders for signs zero and one respectively, the latter using $S=x_6-1$.

Finally $N$ modulo eight recovers $c$ and uniqueness of nonadjacent signed digits recovers the powers and signs. Bounding $x_{10}$ by $T/2$ below and $2T$ above gives $L^{10}/10!+O(L^9)$ choices per key. Thus the coefficient is $990/10!=11/40320$.
\end{proof}

\subsection{The leading constant for fifteen consecutive long arms}
\begin{theorem}[Fifteen long arms]\label{thm:fifteen435}
For $Y^{15}X^d$ with input shift zero and intact translated continuation, set $N=d+22$. For $B=A$ and $B=A_-$,
\[
 \boxed{\displaystyle B(T)=\frac{233}{1663200}(\log_2 T)^{11}
 +O((\log T)^{10}).}
\]
\end{theorem}
\begin{proof}
We give a computer-assisted proof. All new checks are in \texttt{anc/binary435}. Use the negative order and the exponent groups of Theorem~\ref{thm:eleven433}, replacing $11/256$ by $15/256$ and the offset bound by $105$. With $L=\log_2 T$ we may discard $O(L^{10})$ totals from at most ten active groups. Write $m$ for the number of long branches following zero and $k$ for the number of small steps among the $m+1$ steps to $N$. At least $m-7$ pairs lie inside the segment after zero. Each paired span contains a small step and has at most one nonmarker group contributing a nonzero sum, by the same dominance estimate.

Thus $m\ge10$ and $1\le k\le m-10$. For $k=1$ all internal pairs cross the same step. The leftmost paired branch begins a span with at least $m-8$ large steps, leaving at most eight outside and allowing at most nine active groups. This is impossible.

\paragraph{Reduction to blocks.}
Set $b=m+1-k-11$. Enumerate the $k$ small indices in $0,\ldots,m$ and $m-7$ disjoint pairs on $0,\ldots,m-1$. For each pair $i<j$ require $(i,j]$ to contain a small step and at most $1+b$ large steps, since at least ten active groups need representatives outside. If $b=1$, the large steps in all spans with at least two large steps must together belong to a single repeated pair of indices. Indeed the only possible repetition is a double group with nonzero total. For $b=2$ require that some four large indices leave at most one other large index in each span. This is necessary since at most four large steps are in nonsingleton groups, and two singleton groups cannot both occur in one span. This last test allows partial cancellations.

The enumeration in \texttt{shapes.py} gives
\[
\begin{array}{c|rrrrrr}
(m,k)&(12,2)&(13,2)&(13,3)&(14,2)&(14,3)&(14,4)\\\hline
\text{matchings with small sets}&0&0&4&0&0&7
\end{array}
\]
In the surviving cases the eleven large steps are in distinct groups. Each small step occurs alone among the small steps of some paired span. Spans without large steps consist of a single step, of magnitude one or two. In a span containing one large step the signed small sum must be a unit. This follows from the pair distance condition since the small contribution has magnitude at most $15/256$ times the large step. Hence we can enumerate the small steps in $\{\pm1,\pm2\}$. The checks in \texttt{verify435.py} give only units for $m=13$. For $m=14$ there are three successive blocks of four with one block of two inserted at any block boundary, including either end. In each four $A,B,C,D$ the pairs are $A,C$ and $B,D$, with $C-B=\pm1$. The block of two has step of magnitude one or two.

By the interior partial sum bounds the largest two powers have positive signs. Thus
\[
 N=x_{11}+x_{10}+\sum_{i=1}^9\epsilon_i x_i+c,
 \qquad \epsilon_i\in\{-1,1\},\qquad -5\le c\le5,
\]
with integral $c$ and powers of two $x_1\ge256$, $x_{i+1}\ge256x_i$.

\paragraph{Exclusions.}
Of the $5632$ keys the complement of the certified list has 40 members, with counts $26,10,3,1$ for $c=4,-4,5,-5$ respectively. Necessarily $m=14$ and all small steps have sign $e=\operatorname{sgn}(c)$, the isolated step having magnitude $|c|-3$. No long indices differ by three. The forced odd neutral indices of each four are $A+(e-1)/2,D-(e+1)/2$ as in Theorem~\ref{thm:nine432}.

For the finite test collapse each small step, leaving ten interior partial sums of the eleven large steps. Their relative order and membership in $(0,N)$ are unchanged by restoring the bounded corrections. Rank these clusters from zero to nine in increasing order. The external gaps before and after rank $a$ have numbers $a$ and $a+1$, including the two end gaps. The two forced indices occupy the gap after $A$ and before $D$ if $e=1$, and before $A$ and after $D$ otherwise. All six gaps must differ by the terminal count of Theorem~\ref{thm:nine432}. Indeed the even positions interior to each external gap are short branches or even neutrals requiring adjacent odd terminals. In the separation-two case the isolated pair's omission is between its parents, since an exterior adjacent omission would be at distance three from the other parent. Its internal gap is therefore irrelevant to this test. For separation one, the isolated pair also requires one of its two exterior gaps by Theorem~\ref{thm:eleven433}.

The program \texttt{exclude.cpp} permutes the eleven signed powers and tests all four insertion sites. In total $406\,226\,880$ permutations across the 40 keys have all interior sums in range. None passes. Using $32^i$ for $x_i$ gives exact comparisons of the collapsed sums since differences have coefficients in $\{0,\pm1\}$ and the largest term dominates. All sums have magnitude below $2^{56}$.

\paragraph{Certificates.}
The file \texttt{rows.txt} uses nine signs, $c$, a mode and coefficient vectors in the basis $(1,x_1,\ldots,x_{11})$. The fourteen nonzero long indices in spine order are followed by seven triples $(u,o,b)$ and eight terminal indices. The verifier checks the conditions of Theorem~\ref{thm:thirteen434} with these sizes, including all dyadic differences, omission constraints and one distinguished index in each successive interval. The coefficient bound eight again makes lexicographic comparisons exact. The excluded positive indices form nine pairs and one triple separated by at least 16 from one another and the endpoints. The traversal of Theorem~\ref{thm:eleven433} supplies $N-22$ short branches.

For 5591 keys mode zero uses $S=x_{11}-1$ above the last long index, extending the last interval to $N$ for sign zero. For the key with seven initial plus signs followed by two minus signs and $c=-4$, mode $-1$ uses $N$ for sign zero and mode $5$ uses $S=x_5-1$ for sign one. The interior split construction of Theorem~\ref{thm:thirteen434} applies. Both signs give output $2N-1$.

Finally $N$ modulo 16 recovers $c$ and uniqueness of nonadjacent signed digits recovers the remaining data. Bounding the greatest power by $T/2$ for the lower estimate and $2T$ for the upper gives $L^{11}/11!+O(L^{10})$ choices per key. This yields $5592/11!=233/1663200$.
\end{proof}

\subsection{Polynomial counting at binary cutoffs for every fixed odd chain}
\begin{theorem}[Integral factorial multiples]\label{thm:integral435}
For every fixed odd chain of Theorem~\ref{thm:sharp428}, with arbitrary fixed gaps, put $s=H-\alpha$. For each $B\in\{A,A_-\}$ there is an effectively computable polynomial $P_B$ of degree $s$ such that
\[
 B(2^n-1)=P_B(n)\qquad(n\text{ sufficiently large}).
\]
The same conclusion holds at $2^n$, possibly with a different constant term. In particular
\[
 s!C,\ s!C_-\in\mathbb Z_{>0}.
\]
For $Y^{2r+1}X^d$ this gives $s=2r+1-\lceil r/2\rceil$.
\end{theorem}
\begin{proof}
We strengthen the finite description of Theorem~\ref{thm:constant429}. For all sufficiently large $d$ the test is a finite disjunction of existential tests with only powers of two as auxiliary variables. After the powers are chosen, we need only Boolean combinations of linear comparisons and parity tests with fixed integer coefficients in $d$ and the powers.

\paragraph{Reduction to powers.}
Use actual positions. From the virtual endpoint, the fixed listed part of the spine is specified by signed dyadic steps. Each neutral is one signed dyadic step from its listed long parent and its terminal is one more such step away. An omitted branch position is either neutral or a terminal adjacent to a neutral. Indeed the intervening position between it and the next potential branch position on either available side has opposite parity to branches, and two adjacent terminals violate alternation. At an endpoint use the inward side. Thus all omitted positions can be selected from a fixed list of translates of neutrals. Include any boundary positions of branch parity outside the column list separately. Every terminal of branch parity is now among these exceptions. If unused by a neutral, its short parent is specified by another signed dyadic step. All these choices use boundedly many powers, each at most $2N+2$.

Check range, distinctness, incidence and parity as in Theorem~\ref{thm:constant429}. For precision, mark the endpoints, omitted positions, listed branches, neutrals, their terminals and all individually assigned participants. Also mark any boundary exceptions. Sort these positions, allowing required coincidences. On each intervening open interval all positions have the ordinary alternating types by parity. Thus alternation after deleting the neutrals is checked by comparing the first and last surviving types of the nonempty pieces, including singleton marked positions. For the remaining adjacent matching, every unmarked interval consists entirely of participants. After adjoining the participating marked points, each maximal consecutive run must have even length, which suffices as its two types alternate. These are comparisons, emptiness and parity tests on differences of listed expressions. The spanning path argument of Theorem~\ref{thm:constant429} handles the unlisted spine and common output. This proves the reduction for each sign condition.

\paragraph{Long constant runs.}
Read the ordinary binary expansion of $d>0$ from low to high with a fixed number of extra high zeros sufficient for all auxiliary powers. Each of the $q$ power tracks has exactly one bit equal to one. For a linear expression $a_0+ad+\sum b_i y_i$, start its carry at $a_0$. At a column with input bit $u$ and auxiliary bits $v_i$, replace the carry $w$ by
\[
 \left\lfloor\frac{w+au+\sum b_i v_i}{2}\right\rfloor .
\]
Record whether any discarded remainder was nonzero and retain the first remainder for parity. The final carry determines negativity, and equality to zero requires zero carry and all zero remainders. Track also which powers have appeared. Carries stay in a computable finite interval by the recurrence.

On a fixed input bit with all auxiliary bits zero the transition stabilizes under iteration. Indeed $w\mapsto\lfloor(w+au)/2\rfloor$ is nondecreasing on a finite invariant interval, so each orbit becomes constant, and the remainder flags then stabilize too. Choose a common stabilization time $D\ge1$ for all tests and both bits, including the first-column flag. In a constant input run at most $q$ columns have any auxiliary bit set. Consequently once the length is at least
\[
 R=q+(q+1)(D+1),
\]
some uninterrupted stretch of at least $D+1$ ordinary columns can be lengthened or shortened by one without changing the final state. This works in either direction between successive lengths at least $R$, preserving the single bit on every power track. Hence acceptance depends on each run length only through its minimum with $R$. Increase $R$ if needed so any expansion with such a long run is beyond the finite initial exceptions. The extra high zeros are kept separate throughout.

\paragraph{Counting the types.}
The number of runs itself is bounded. In the negative order the long branch at scaled zero is connected to $N$ by at most $m_0$ signed dyadic steps, with $m_0$ as in Theorem~\ref{thm:constant429}. Hence $d$ is a sum of boundedly many signed powers, expanding the fixed offset as well. Add positive terms first and subtract negative terms afterwards, always staying nonnegative. Each operation flips a single contiguous block of bits and adds at most two changes of bit. This gives an effective run bound.

Enumerate the resulting finite types of canonical expansions ending in a high one, recording each length below $R$ exactly and every other length as at least $R$. Test the shortest representative of each type. For an accepted type let $b$ be its minimum total length and $j$ its number of variable runs. Its contribution through $2^n-1$ for $n\ge b$ is
\[
                         \binom{n-b+j}{j}
\]
by distributing at most $n-b$ extra bits. Include $d=0$ separately. These disjoint types give the promised polynomial, whose degree is $s$ by Theorem~\ref{thm:sharp428}. Its leading coefficient is the number of accepted types with $s$ variable runs divided by $s!$. This coefficient agrees with the one in Theorem~\ref{thm:constant429}. Membership of $2^n$ is eventually constant by the same run test.
\end{proof}

\subsection{A uniform reduction for comparing the two leading constants}
Fix $r\ge1$ and $Y^{2r+1}X^d$ at shift zero with intact continuation. Write
\[
 a=\lceil r/2\rceil,\quad s=2r+1-a,\quad N=d+3r+1,\quad L=\log_2 T.
\]
We reduce the comparison to a finite set of signed patterns for each $r$. We also give two sufficient conditions for transferring negative placements.

\begin{theorem}[Rigidity of the leading negative orders]\label{thm:rigid436}
Outside $O_r(L^{s-1})$ lengths through $T$, every negative placement has
\[
 N=x_s+x_{s-1}+\sum_{i=1}^{s-2}\epsilon_i x_i+c,
 \qquad \epsilon_i\in\{-1,1\},
\]
where the powers of two $x_i$ have arbitrarily prescribed fixed minimum size and successive minimum ratio. The implied constant may depend on these fixed bounds. The correction belongs to
\[
 D_r=\begin{cases}
 \{-a,-a+2,\ldots,a\},&r\text{ even},\\
 [-a-1,a+1]\cap\mathbb Z,&r\text{ odd}.
 \end{cases}
\]
In the spine segment from the long branch at zero to the virtual endpoint $N$, the large steps are precisely these $s$ signed powers, once each. If zero is first among the long branches, the following branches form blocks of four, with one additional block of two when $r$ is odd. In each four the middle step is a signed unit and in the two the step has magnitude one or two. The only other possibility is that $r$ is odd and zero is second, with one unpaired branch among the subsequent blocks of four, at a block boundary.
\end{theorem}
\begin{proof}
Use the strengthened pairing of Theorem~\ref{thm:seven431}. Suppose $m=2r-h$ long branches follow zero. Of the $r$ pairs at least $p=r-h$ lie wholly after zero. Group exponents of the $m+1$ steps to $N$ with the marker at zero as in Theorem~\ref{thm:eleven433}, separating groups at gaps of $G$ or more, where $2^G>100(2r+1)$ and $G$ can be increased at will. With fewer than $s$ active groups there are $O_r(L^{s-1})$ totals, since all within-group offsets are bounded and only active minima need be chosen. Otherwise $h\le a$, so $p\ge0$. Select $p$ internal pairs. Every span meets the small steps in the marker group and contains at most one nonmarker group of nonzero span sum, by the same dominance argument with $(2r+1)2^{-G}$ in place of $11/256$.

Let $k$ count small steps and $b=m+1-k-s=a-h-k$. At most $2b$ large steps belong to nonsingleton groups. Assign each selected pair to its first small step. If $q>0$ pairs are assigned to a step, the run from their leftmost endpoint up to that step contains at least $q-1$ preceding large steps. At most one of these lies in a singleton group. The runs are disjoint, so
\[
 p\le 2k+2b,\qquad 2k+2b-p=2a-r-h\in\{0,1\}.
\]
In particular $h\le 2a-r$. The same argument works from the right using the last small step.

\paragraph{Eliminating repetitions.}
If $b>0$, at least $2b-1$ large steps are in nonsingleton groups. If all these groups are doubles, none can cancel: a cancelling double would cost two steps of excess instead of one, leaving at most $2b-2$ repeated steps. In this case a run with $q\ge3$ needs exactly two preceding large steps in the same double, so $q=3$. Thus $p\le2k+b$, forcing $b=1$ and $p=2k+1$. Some three left endpoints are consecutive immediately before their assigned cut, with the two intervening steps the unique double. From the right the same two steps join three right endpoints, impossible for disjoint pairs.

If any group has size at least three, there are at most $2b-1$ repeated steps, hence exactly that many. Both directional counts must be tight. In the left count every small step receives at least two pairs and the run before it has exactly $q-1$ large steps, one singleton and $q-2$ repeated steps. Indeed the sum of the lower bounds $\max(q-2,0)$ is at least $p-2k=2b-1$, exhausting all repetitions. Thus every repeated step joins two consecutive left endpoints. The reverse count makes them right endpoints as well. This excludes $b>0$.

\paragraph{The remaining pairing.}
Now $k=a-h$ and all large steps are distinct and separated. Cut the list of $m$ branches at its internal small steps. Each cut can receive at most two pairs from either direction. Since $p\ge2k-1$, every small step is internal when $k>0$. At each cut the left endpoints assigned there can only be the last two branches before it, and the right endpoints assigned there can only be the first two after it.

If $p=2k$, all these places are used. No pair can cross two cuts because the intervening cell has at least four branches. At each cut the only matching avoiding two large steps in one span pairs first with third and second with fourth. Any unused branch is outside these fours. This also covers $k=0$.

If $p=2k-1$, all branches are paired. Each interior cell has at most four branches and each end cell at most two. Total deficiency from these capacities is two. A pair crossing two cuts therefore traverses an interior cell of exactly two branches and uses its only large step. The flanking cells are full, so the crossing pair must join the immediate neighbors of that cell. The other left endpoint at the first cut must pair with the first branch in the cell, and symmetrically at the second cut. These two spans force signed units at both cuts. The crossing span would then require their sum to be a signed unit, impossible. Thus all pairs cross just one cut. Exactly one cut receives one pair, the others two, giving the stated blocks.

A span with one large step requires a signed small sum of magnitude one, by separation and the pair distance condition. A lone dyadic step in a paired span has magnitude one or two. This proves the correction bounds. Finally, a negative large step requires a larger positive step both before and after it by the strict interior bounds. This proves the two leading signs.
\end{proof}

\begin{corollary}[One test length per key]\label{cor:keys436}
There is an effective $g=g(r)$ such that, for $B=A,A_-$, the corresponding leading constant equals
\[
 \frac1{s!}\#\left\{(\epsilon,c)\in\{-1,1\}^{s-2}\times D_r:
 d=2^{sg}+2^{(s-1)g}+\sum_{i=1}^{s-2}\epsilon_i2^{ig}+c-3r-1
 \text{ passes the test for }B\right\}.
\]
\end{corollary}
\begin{proof}
For a fixed key, write the powers as $2^{n_i}$. Once $n_1$ and the gaps are sufficiently large, changing any one gap by one inserts or removes a bit in a long constant run of $d$. Indeed split $d=2^{n_i}U+V$ at the gap just below $n_i$, including the offset in $V$. The upper part $U$ is positive and $|V|<2^{n_i-R-2}$ for sufficiently large gaps, with $R$ from Theorem~\ref{thm:integral435}. For $V\ge0$ pad with zeros, and for $V<0$ use $U-1$ and pad the low part with ones. This works also when $U-1=0$. Hence the test is constant throughout each separated family. Choose $g$ large enough also to distinguish corrections modulo $2^g$. Uniqueness of nonadjacent signed digits separates the keys. Each accepted key contributes $L^s/s!+O_r(L^{s-1})$ by choosing exponents, and Theorem~\ref{thm:rigid436} covers all other contributions.
\end{proof}

\begin{proposition}[Transfer across a long final interval]\label{prop:tail436}
For sufficiently large $N$ depending on $r$, suppose a negative placement has every scaled long index below $X/4$, where $X$ is a sufficiently large power of two with $X\le N$. Then a common output exists. In particular this covers every leading order of Theorem~\ref{thm:rigid436} in which the largest power is the final join.
\end{proposition}
\begin{proof}
Use positions relative to $1+p$ for sign $p$. Changing from sign zero to sign one replaces $2N-1$ by $-2$. All omissions are within two columns of long parents by Lemma~\ref{lem:odd427}, and all neutrals are in these gaps or at $-1$. Put $K=X/4+4$. The branches $2j$ for $K\le j<N$ are short. They require adjacent odd terminals. In the range of odd indices $K-1\le t<N$ (position $2t+1$), exactly one position is left over after these branches are matched. If its index is at least $K$, its partner is an odd neutral $2w+1$, since an even partner outside this tail would have to be adjacent. Reassign this neutral to index $w+X/2$, which lies in $[K,X-2]$. If the leftover index is $K-1$, keep its assignment. In either case let $t$ denote the resulting reserved index.

Give branch $2(X-1)$ the terminal $-2$. For $K\le j<X-1$ give $2j$ the terminal $2j-1$ if $j\le t$, and $2j+1$ otherwise. For $X\le j<N$ use $2j-1$. This exhausts the new tail with the reserved position removed. Alternation holds since the initial neutral $-1$ is now preceded by a terminal and the final terminal was removed. All unchanged differences persist, including the join, and the scaled branch order gives the same output.

When $X=x_s$ is the final join, the preceding indices after zero are bounded by the sum of the smaller magnitudes and bounded corrections, less than $X/16$ for sufficiently large separation. If a long branch precedes zero its index $z$ is dyadic and its paired index $u$ after zero exceeds four, by the block description. Were $z\ge X/4$, then $z-u$ would be strictly between $z/2+1$ and $z-1$, contradicting the pair distance condition. Thus the proposition applies.
\end{proof}

\begin{proposition}[Transfer using an interior interval]\label{prop:middle436}
In the same relative coordinates suppose $X$ is a sufficiently large power of two, $N>X$, and all long indices lie below $X/16$ or within $X/16$ of $X$. Write $M$ for their maximum, with $M>3X/4$. Suppose an odd neutral $2w+1$ takes a terminal $2t+1$ with $M\le t<N$. Put $I=X/8$, $J=3X/4$. Let $v$ be the unique index in $[I-1,J]$ whose odd position is not used by the short branches $2j$, $I\le j\le J$. A common output exists if either
\[
 w<I\qquad\text{or}\qquad v<X/4-1.
\]
\end{proposition}
\begin{proof}
The central interval contains no omissions or neutrals, by the gap description, so its short branches use all but one of the indicated odd positions. Beyond $M$ an omission could only be at $M+1$, with an odd neutral at $2M+1$ and the other neutral at $2M+2$ (a second outside parent is unavailable). This would leave too few odd positions for the adjacent terminal demands of the $N-M-1$ even positions after $2M$ and the stated extra terminal. Thus there is no such omission. On removing the final odd position and freeing the assignment of $2w+1$, match every $2j$ for $M<j<N$ to $2j-1$.

Choose a short branch $2S$ for the new terminal $-2$ and a new terminal index $u$ for $2w+1$ as follows:
\[
\begin{array}{c|c|c}
\text{condition}&S&u\\\hline
w<I,\ v<X/2-1&X/2-1&w+X/2\\
w<I,\ v\ge X/2-1&X/2-1&w+X/4\\
w\ge I,\ v<X/4-1&X/4-1&w-X/2
\end{array}
\]
In the last row $|w-X|\le X/16+3$ by the location of the neutrals. In all rows $u,v$ occupy opposite sides $[I-1,S-1]$ and $[S,J]$, and the two new differences are dyadic. Retain the old assignment at $v$. On each side match the remaining branches to their adjacent odd positions, using the lower neighbor up to the reserved index and the upper one thereafter. Alternation and the common output follow as in Proposition~\ref{prop:tail436}.
\end{proof}

These transfers do not by themselves establish equality for all $r$. In particular, the final interval may have a forced odd neutral instead of a terminal assigned to an odd neutral. The comparison in Corollary~\ref{cor:keys436} allows different orders for the two signs.

\subsection{Ordering the blocks and the constant for seventeen long arms}

For the separated powers in Theorem~\ref{thm:rigid436}, suppose $r=2a$. Collapse the middle signed unit of each four $A,B,C,D$ to obtain three clusters $A,\{B,C\},D$. Keep zero and $N$ as singleton clusters. Between successive clusters in spine order there is one signed large step, giving $3a+1$ such steps. The bounded corrections cannot affect the order of different clusters.

\begin{lemma}[Recursive gap test]\label{lem:gap437}
Give each four the three symbols $R,0,L$ when $C-B=1$, and $L,0,R$ when $C-B=-1$. Give the endpoints symbol $0$. In increasing numerical order the adjacent word $RL$ is forbidden for a negative placement. The following recursion decides exactly whether an ordering of the signed large steps respects this restriction and the strict interior bounds.
\begin{enumerate}
\item For an interval of successive clusters use a word of signs in increasing order of magnitude, one sign per intervening step. Record the possible pairs of bits indicating whether the first cluster in numerical order has symbol $L$ and the last has symbol $R$. For one cluster read the bits directly.
\item Remove the largest sign and distribute the remaining word into two complementary subsequences, preserving order within each. If the first has length $b$, take the first $b+1$ clusters for the left child and the rest for the right. If the interval contains either global endpoint, require the removed sign to be positive.
\item Combine the child lists in left-to-right order for a positive sign and in reverse child order for a negative sign, preserving each child's internal numerical order. Reject a join when the first list ends in $R$ and the second begins in $L$. Retain the two outer bits. Take the union over all splits.
\end{enumerate}
To require the largest step to be the final join, restrict the root's right child to one cluster.
\end{lemma}
\begin{proof}
There is no separation three between long indices, so consecutive omissions are impossible. As in Theorem~\ref{thm:nine432}, the forced odd neutral indices of the four are $A+(e-1)/2$ and $D-(e+1)/2$ with $e=C-B$. The symbols point to the exterior gap occupied by each such index. An $RL$ adjacency places two in the same gap, contradicting the negative terminal count.

The largest intervening step dominates the displacement between any cluster in the first child and any cluster in the second. This orders the two lists and proves the endpoint rule, since zero must be first and $N$ last in numerical order. Conversely imposing the rule recursively puts both endpoints in their required positions. Every permutation determines such splits, and any two child realizations can be combined using the prescribed subwords. Only the joining adjacency is new. This proves the recursion by induction. Passing this test alone does not establish the remaining terminal assignments.
\end{proof}

\begin{theorem}[Seventeen long arms]\label{thm:seventeen437}
For $Y^{17}X^d$ with input shift zero and intact translated continuation, put $N=d+25$. For both $B=A$ and $B=A_-$,
\[
 \boxed{\displaystyle B(T)=\frac{1429}{889574400}(\log_2 T)^{13}
                        +O((\log T)^{12}).}
\]
\end{theorem}
\begin{proof}
By Theorem~\ref{thm:rigid436} we have eleven free signs, two positive leading powers, and the sum $c$ of four signed units. The finite checks in \texttt{anc/binary437} give the following counts.
\[
\begin{array}{c|rrrrr|r}
 c&-4&-2&0&2&4&\text{total}\\\hline
 \text{excluded by the gap test}&69&1&0&3&164&237\\
 \text{certified for both signs}&1979&2047&2048&2045&1884&10003
\end{array}
\]
For necessity, \texttt{gap.cpp} applies Lemma~\ref{lem:gap437} to every choice of the four units with the given sum for each key outside the common-row list. The first row counts keys for which all choices fail. The two boundary bits have four possible values, so a set of values fits into a four-bit mask. Equal pairs of subwords with the same lengths can be merged, since the recursion uses only relative order.

For sufficiency, \texttt{verify437.py} checks \texttt{rows.txt} independently of the search. The first fields are eleven signs in increasing magnitude, $c$ and the mode. In the basis $(1,x_1,\ldots,x_{13})$ the remaining fields give sixteen nonzero long indices in spine order, eight triples $(u,o,b)$ and nine terminal indices as in Theorem~\ref{thm:thirteen434}. The coefficient bound eight makes all comparisons exact for successive ratios and first power at least 256. The verifier checks distinctness, the spine steps and join, the partition into pairs, omissions and dyadic differences. In particular the eight $\min(u,o)$ and nine terminal indices occupy precisely one place each in the successive intervals of the sorted long indices including zero with the additional split point. The twenty-four positive indices removed from the initial traversal form twelve separated pairs. Thus the same traversal supplies $N-25$ short branches.

For 9985 keys mode zero takes the split point $x_{13}-1$ above all long indices for sign one and extends the last interval to $N$ for sign zero. For 18 other keys mode $-1$ uses $N$ for sign zero and a positive mode $j$ uses $x_j-1$ for sign one. The assignment of Theorem~\ref{thm:thirteen434} gives common output $2N-1$ even for an interior split. The verifier checks equality of the two certified key sets and checks their complement against the recursion. Corollary~\ref{cor:keys436} now gives $10003/13!=1429/889574400$.
\end{proof}

\begin{proposition}[Obstruction to putting the largest step last]\label{prop:last437}
For seventeen long arms there are at least ten admissible leading keys for which no negative order can put the largest large step at the final join in the separated block description. All have $c=-4$. Their negative exponent ranks, counted from the smallest magnitude, are
\[
 \{i,10,11\}\quad(1\le i\le8),\qquad
 \{8,9,11\},\quad\{8,9,10\}.
\]
The exceptional keys with separate orders in Theorems~\ref{thm:thirteen434} and~\ref{thm:fifteen435} have the same obstruction.
\end{proposition}
\begin{proof}
For the ten keys the unrestricted test passes and the restricted root test of Lemma~\ref{lem:gap437} fails, as checked by the same verifier. The certificates above establish admissibility. For thirteen arms use three negative units and negative ranks seven and eight. For fifteen arms use three negative units in the fours and the isolated pair with step $-1$, with negative ranks eight and nine. The alternative with zero second has correction of magnitude at most three. Collapse the isolated pair to a single cluster which may point either way, since its omission must be immediately outside the pair. The program allows both directions at each of the four insertion sites. Again the restricted tests fail. Thus Proposition~\ref{prop:tail436} cannot settle the general comparison merely by moving the largest step to the end.
\end{proof}

\subsection{Common placements for almost all leading keys}

Write $r=2b+\delta$ with $\delta\in\{0,1\}$ and $b\ge1$. There are $4b+2\delta+1$ long arms. In the notation of Theorem~\ref{thm:rigid436} set
\[
 s=3b+1+\delta,\quad n=s-2,\qquad
 U_r=\frac{2^n|D_r|}{s!}.
\]
Write $C_r^*$ and $C_{r,-}^*$ for the two constants indexed here by $r$ rather than the number of arms. Corollary~\ref{cor:keys436} gives $C_r^*\le C_{r,-}^*\le U_r$. We give an explicit construction and bound the proportion of keys it misses.

\begin{theorem}[Exponential comparison]\label{thm:exp438}
For $b\ge24$, put $k=\lfloor b/8\rfloor$. Then
\[
 \boxed{\displaystyle
 1-2\exp(-k/54)\ \le\ \frac{C_r^*}{U_r}
 \ \le\ \frac{C_{r,-}^*}{U_r}\ \le\ 1.}
\]
In particular $0\le1-C_r^*/C_{r,-}^*\le 2\exp(-k/54)$. The comparison concerns the leading constants as $r$ grows, with the counting limit taken first for each fixed $r$.
\end{theorem}

We first specify a placement rule. In increasing magnitude order let $w$ be the word of signs of $x_1,\ldots,x_n$. Let $Y=x_{s-1}$ and $X=x_s$. All powers are sufficiently separated for the fixed $r$, with first power and ratios at least $256(r+1)$. Write
\[
 c=2p-b+g,\qquad 0\le p\le b,
\]
where $g=0$ for $\delta=0$ and $g\in\{-2,-1,1,2\}$ otherwise. These choices cover $D_r$ since for $b\ge1$ the translates of $\{-2,-1,1,2\}$ by $-b,-b+2,\ldots,b$ cover $[-b-2,b+2]\cap\mathbb Z$.

Start the scaled spine at long index zero, take step $Y$, place $b$ fours and, if required, a pair, then take the final step $X$ to $N$. The fours each have steps $P,e,Q$ with $e=\pm1$, exactly $p$ of them positive. The optional pair has step $g$. The remaining large steps connect blocks. Every nonzero long index is within $Y/8$ of $Y$, because the sum of the smaller powers and corrections is less than $Y/8$.

\paragraph{Assignments within a four.}
Write $A,B,C,D$ for its indices. Use the triples
\[
 (A,A+e,C),\qquad (D,D-e,B)
\]
of Theorem~\ref{thm:thirteen434}. Their odd neutral indices are $A+(e-1)/2$ and $D-(e+1)/2$. For a single four use the following rule.
\[
\begin{array}{c|c|c|c}
 e&\text{selected step}&\text{terminal indices in triple order}&
 \text{required numerical adjacency}\\\hline
 +1&P>0&A-1,\ B&A,B,C\\
 -1&Q<0&C,\ D-1&D,C,B
\end{array}
\]
Here adjacency means consecutive in the sorted list of long indices. It holds if the selected large step is smaller in magnitude than its two neighboring large steps, ignoring units. Indeed any other cluster is separated from the nearer end in spine order by a sum containing a larger term, which dominates all smaller terms. Thus it is outside the indicated three indices. In either row the neutral and terminal indices together occupy exactly the four gaps immediately preceding the four long indices in numerical order. For example in the first row $A-1,A,B,D-1$ serve the gaps before $A,B,C,D$ respectively. All terminal differences are dyadic, of magnitudes one and $|Q|$ in the first row and $|P|$ and one in the second.

For the optional pair let $u<v$ be its indices. If $v-u=1$, use $(u,u-1,v)$ with terminal index $u$. If $v-u=2$, use $(u,u+1,v)$ with terminal index $u-1$. These occupy the gaps before $u,v$.

\begin{lemma}[Selection by ranks]\label{lem:rank438}
For $b$ ordinary fours and the optional pair, suppose $b$ ranks
\[
 i_1<\cdots<i_b,\qquad i_j\le3j-2
\]
can be selected in $w$ with exactly $p$ plus signs. Then the preceding construction works for both signs of the placement.
\end{lemma}
\begin{proof}
For each selected plus sign put its step at $P$ in a positive four, and for each minus sign at $Q$ in a negative four. Put the largest selected step at the first $P$ if positive or the last $Q$ if negative, arranging all other blocks arbitrarily. One neighboring large step of this selection is already supplied by $Y$ or $X$. Fill the other neighboring positions with larger unused magnitudes, processing selections in decreasing order. Selected steps are never neighbors since successive fours have a connecting step. For ranks $i_j,\ldots,i_b$ at most $2(b-j+1)-1$ interior neighbors are needed, and there are
\[
 n-i_j-(b-j)\ge 2(b-j+1)-1
\]
unselected ranks above $i_j$. Shared positions only reduce the demand. Fill any unused positions arbitrarily.

For clarity, complete the construction in relative positions obtained by subtracting $1+\eta$ for sign $\eta=0,1$. The nonzero long indices and omissions are separated pairs, except for one triple when $\delta=1$, with successive runs at distance at least 16 by dominance of large steps. The same is true of the two-four construction below. Use the traversal of Theorem~\ref{thm:eleven433} for the initial short branches. Give index zero the neutral $-1$ and terminal index $X/2-1$, meaning actual relative terminal $2(X/2-1)+1$. This fills the last gap, ending at $N$ for sign zero and $X-1$ for sign one. All earlier gaps have one distinguished index each. The adjacent assignments of Theorem~\ref{thm:thirteen434}, including $2(X-1)$ to $-2$ in sign one, now give common output $2N-1$.
\end{proof}

\paragraph{Two fours together.}
A second rule accommodates two small powers with signs opposite to the desired units. Let $u<v<w'<z<t$ be five separated powers and $\tau=\pm1$. Use the seven steps
\[
             -u,\ 1,\ -v,\ w',\ z,\ 1,\ \tau t
\]
on $A,B,C,D,E,F,G,H$ in spine order. Use the same triples for both fours and terminal indices
\[
                     A-1,\ B,\ D,\ F
\]
in triple order. The four odd neutral indices are $A,D-1,E,H-1$, and the terminal differences have magnitudes $1,v,w',t$. In increasing order the branches are
\[
 D,B,C,A,E,F,G,H\quad(\tau=1),\qquad
 H,D,B,C,A,E,F,G\quad(\tau=-1).
\]
For $\tau=1$ the preceding gaps are occupied respectively by
$D-1,D,B,A-1,A,E,F,H-1$. For $\tau=-1$ move $H-1$ to the front of this list. The rule therefore works whenever these eight branches form an uninterrupted interval in numerical order. Reversing the spine list while retaining the physical assignments gives two negative units with the five large signs negated, read in reverse spine order. In increasing magnitude order this permits two initial plus signs followed by two minus signs and either final sign.

\begin{proof}[Proof of Theorem~\ref{thm:exp438}]
Call a sign word balanced here if each prefix of length $j\ge3k$ has between $4j/9$ and $5j/9$ occurrences of each sign. We show that every correction works for such a word. Choose a representation $2p-b+g$ as above. Let $\sigma$ be a majority sign among the desired $b$ units, breaking ties arbitrarily.

Take the first $2k$ signs opposite to $\sigma$ in the word, all within the first $6k$ places. Take $2k$ signs equal to $\sigma$ in positions $6k+1$ through $12k$; there are at least $4(12k)/9-5(6k)/9=2k$. Reserve also the last $2k$ letters, disjoint since $n\ge14k$. Pair the first two selections separately in order. One pair from each selection and one of the first $k$ reserved letters give each of $k$ two-four constructions with units $\sigma$. Use the last $k$ letters as connecting steps leading into these constructions, which follow the ordinary blocks. Each connector dominates all within-block steps. Thus different groups cannot interlace in numerical order, by considering the largest connector between any two groups. In particular each eight-branch list is uninterrupted. The right boundary step of the ordinary part is now the first connector, still larger than every ordinary interior step.

There remain $m=b-2k$ ordinary fours, the possible pair and a residual word of length $3m-1+\delta$. We verify the rank condition. For nested prefixes of lengths $3i-2$, $1\le i\le m$, the minimum number of selections of the nonpreferred sign equals
\[
 \max\bigl(0,\max_{1\le i\le m}(i-f_i)\bigr),
\]
where $f_i$ counts preferred signs in that prefix. Indeed, choose a fresh preferred letter whenever possible. A forced nonpreferred choice raises the count to $i-f_i$, and each such lower bound is necessary. Every intermediate count between the two extrema is possible, since any feasible set can be changed into the first $m$ ranks by successive replacements with smaller unused ranks, changing the count by at most one per replacement.

In the residual word every prefix of length $j=3i-2$ contains at least $i$ copies of $\sigma$. Until the first $2k$ opposite letters have been deleted the surviving letters are all $\sigma$. Thereafter the original prefix exceeds $3k$ since its first $3k$ letters contain at most $5k/3$ opposite signs. If $f$ of the later $2k$ chosen copies of $\sigma$ have also been removed, the original prefix has length $j+2k+f$. Hence at least
\[
              4(j+2k+f)/9-f
\]
copies survive. For $f=0$ this is at least $(j+2)/3$. For $f>0$ we have $j\ge4k$, so the bound is at least $4j/9-2k/9\ge(j+2)/3$ since $k\ge3$. Conversely at least $i-2k$ opposite signs survive, trivially for $i\le2k$ and otherwise by $4j/9-2k\ge i-2k$. Thus we may select from $2k$ to $m$ copies of $\sigma$, including the required number, which is at least $b/2-2k\ge2k$. Apply Lemma~\ref{lem:rank438} and the two-four rule.

Finally take independent fair signs with partial sums $S_j$. Failure of balance implies $|S_j|>j/9$ for some $j\ge3k$. The process $\exp(S_j/9-j/162)$ starts at one and has conditional expected multiplier at most one by $\cosh t\le\exp(t^2/2)$. Freeze it at the first upper crossing after or at $3k$ or at the end of the word. Its expectation remains at most one by successive conditioning, and on crossing its value exceeds $\exp(k/54)$. Applying the same argument to $-S_j$ proves the claimed exceptional fraction. Count all corrections for each balanced word by Corollary~\ref{cor:keys436}.
\end{proof}

\begin{corollary}[A bound for every $b\ge1$]\label{cor:short438}
With $\varphi=(1+\sqrt5)/2$,
\[
 0\le 1-\frac{C_r^*}{C_{r,-}^*}
 \le 1-\frac{C_r^*}{U_r}\le\frac{\varphi}{b+1}.
\]
\end{corollary}
\begin{proof}
Use only Lemma~\ref{lem:rank438}. For sign $\sigma$ let $F_i$ count its occurrences in the first $3i-2$ places and put $D_\sigma=\max(0,\max_{1\le i\le b}(i-F_i))$. The greedy argument above gives every plus count from $D_-$ to $b-D_+$. Write $D=D_-+D_+\le b$.

For independent fair signs, $Z_i=i-F_i$ begins at zero or one with equal probability. Each subsequent independent increment has distribution $1-\mathrm{Bin}(3,1/2)$. For $\theta=2+\sqrt5$ we have $\theta((1+\theta^{-1})/2)^3=1$. Thus $\theta^{Z_i}$ has conditional expected multiplier one. Freezing at the first visit to $Z_i\ge j$ or at $b$ gives
\[
 \Pr(D_\sigma\ge j)\le(1+\theta)\theta^{-j}/2\qquad(j\ge1).
\]
Summation yields $\mathbb E D\le(1+\theta)/(\theta-1)=\varphi$.

For $\delta=0$ the rank construction misses at most $D$ of $b+1$ corrections. For $\delta=1$, translating $\{-2,-1,1,2\}$ by the available values of $2p-b$ misses $2D$ of $2b+5$ corrections when $D<b$, and $2D+1$ when $D=b$. The missed fraction is at most $(2+1/b)D/(2b+5)\le D/(b+1)$. Average over all sign words.
\end{proof}

\subsection{Terminal reassignment and nineteen consecutive long arms}

Here is an exact test for a restricted form of transfer. We keep the scaled spine and the relative positions of the neutrals, including their parents, and allow all terminal edges to change.

\begin{proposition}[Terminal reassignment with fixed neutrals]\label{prop:terminal439}
Suppose the relative positions are measured from $1+p$ for sign $p$. Consider the assignments by triples of Theorem~\ref{thm:thirteen434}, with long indices $J$ including zero, odd neutrals $2h+1$ for $h\in H\cup\{-1\}$ where $H\subseteq[0,N-2]$, and even neutrals at the omissions. Assume all triples, spine edges, occupancies and alternation before assigning terminal edges are valid. Thus the even positions $2j$ for $0\le j<N$, $j\notin J$, are short branches or even neutrals. For either sign the existence of a terminal assignment can be decided by $O(|J|^2)$ bipartite matching tests on graphs of order $O(|J|)$, independently of $N$ in the number of tests.
\end{proposition}
\begin{proof}
Use an ordered list of cut indices and a set of sources. For sign zero the cuts are $J\cup\{N\}$, and the sources are $H\cup\{-1\}$. For sign one the terminal $-2$ must be used. Its only possible odd partner is $-1$, since odd differences must be one. In this case use cuts $J$ and sources $H$. Otherwise its partner is $2S$ where $0<S<N$, $S\notin J$ and $S+1$ is dyadic. This includes an even neutral if $S$ is omitted. Use cuts $J\cup\{S\}$ and sources $H\cup\{-1\}$.

For each pair of successive cuts $l,r$, the $r-l-1$ intervening even positions require adjacent odd terminals. Hence exactly one odd index of $[l,r)$ is either in $H$ or taken by a source. In sign one, beyond the final cut all remaining even positions must use their lower odd neighbors, as follows backwards from $2N-2$. Reject if any member of $H$ lies there, or two members lie in one interval. Remove intervals containing a member of $H$. Match sources bijectively to the remaining intervals, joining $w$ to $[l,r)$ if some $w\pm2^i$ with $i\ge0$ lies there. A matching suffices because after reserving the distinguished index $t$ in each interval, assign $2j$ to $2j-1$ for $j\le t$ and to $2j+1$ otherwise within the open cut interval. This also proves necessity.

To reduce the choices of $S$, consider each open gap $(a,b)$ between consecutive entries of $J\cup\{N\}$. Within it, only the split at $S$ changes. For each source compute the least and greatest reachable indices in $[a,b)$ if any, by rounding the two possible distance intervals to powers of two. A left incidence begins when $S$ exceeds the least, and a right incidence ends when $S$ exceeds the greatest. For $b=N$ only the left interval is present. Include also the changes at $h+1$ for $h\in H\cap[a,b)$. These $O(|J|)$ events and the initial value $a+1$ partition the integer choices into ranges on which the test is constant. From each range test at most one admissible $S$, found by rounding its lower bound plus one up to a power of two and subtracting one. This gives the claimed bound.
\end{proof}

\begin{theorem}[Nineteen long arms]\label{thm:nineteen439}
For $Y^{19}X^d$ with input shift zero and intact translated continuation, put $N=d+28$. For $B=A$ and $B=A_-$,
\[
 \boxed{\displaystyle B(T)=\frac{4811}{7925299200}(\log_2 T)^{14}
                   +O((\log T)^{13}).}
\]
\end{theorem}
\begin{proof}
Theorem~\ref{thm:rigid436} gives twelve free signs, the two largest powers positive, and $-6\le c\le6$. Of the $53248$ keys, the certificates in \texttt{anc/binary439} cover $52921$ for both signs. The remaining counts are
\[
\begin{array}{c|rrrrrr|r}
 c&-6&-5&-3&3&5&6&\text{total}\\\hline
 \text{excluded}&13&81&1&3&194&35&327
\end{array}
\]
For every key in this table zero must be first among the long branches. Otherwise four units give an even correction of magnitude at most four. Consequently the four fours have unit steps $e_1,\ldots,e_4$ and an additional pair with step $g\in\{-2,-1,1,2\}$ is inserted at one of five block boundaries, with $\sum e_i+g=c$.

Apply Lemma~\ref{lem:gap437} to the four triples of symbols with one further cluster at the chosen boundary. For $|g|=1$ give this cluster either $L$ or $R$, since the omission must be just outside the pair. For $|g|=2$ use the unmarked symbol, imposing no external demand from that cluster. Indeed the omission then lies between its two parents, as in Theorem~\ref{thm:fifteen435}. No two long indices differ by three, so there are no consecutive omissions. Thus the exterior gap restriction on the other clusters persists. The program \texttt{gap.cpp} checks every allowed choice and finds no admissible order for any key in the table. The independent implementation \texttt{independent.py} works directly with strings of signs and boundary symbols.

For the lower bound the format of Theorem~\ref{thm:seventeen437} now uses twelve signs, $c$, the mode and coefficient vectors in the basis $(1,x_1,\ldots,x_{14})$. Each row gives eighteen nonzero long indices, nine triples and ten terminal indices. The verifier \texttt{verify439.py} checks the coefficient bound eight, spine differences, omission and pairing conditions, dyadic arm differences and one distinguished index in every successive interval. The positive indices excluded from the initial traversal form twelve pairs and one triple separated by at least 16 from one another and the endpoints, giving $N-28$ short branches by Theorem~\ref{thm:eleven433}. Mode zero supplies a common row for $52855$ keys using $x_{14}-1$ above all long indices. For the other 66 certified keys the negative rows use mode $-1$ and the positive rows use mode $j>0$ with split $x_j-1$. In every case the two orders give common output $2N-1$. The verifier checks equality of the two certified key sets and checks their complement against the recursive test. Corollary~\ref{cor:keys436} gives $52921/14!=4811/7925299200$.
\end{proof}

\paragraph{What terminal reassignment can recover.}
At the specific powers $x_i=256^i$, \texttt{transfer439.py} applies Proposition~\ref{prop:terminal439} to the 132 separate rows. Of the 66 negative rows, 17 admit positive completion with the same relative neutral assignments. Of the 66 positive rows, 21 admit negative completion. Their union covers 28 keys. Thus for 38 keys neither of the two archived assignments suffices by terminal reassignment alone at these powers. The test concerns only the archived assignments and cannot separate the two constants.

\subsection{A recurrence in the number of consecutive arms}

In this subsection the subscript $n$ counts long arms. Write $C_n$ for the common leading constant of $Y^nX^d$ and $C_{n,-}$ for the negative constant. All assertions below apply separately to the two sequences. Write
\[
 n=4b+1+2\delta,\qquad \delta\in\{0,1\},\qquad
 s_n=3b+1+\delta.
\]
For $n\ge3$ put
\[
 D(n)=\begin{cases}
 \{-b,-b+2,\ldots,b\}&\delta=0,\\
 [-b-2,b+2]\cap\mathbb Z&\delta=1,
 \end{cases}\qquad
 K_n=\{-1,1\}^{s_n-2}\times D(n).
\]
The sign word in a key excludes the two largest powers, always positive. Use $E_n$ for the set of excluded keys for the chosen sequence, as determined by Corollary~\ref{cor:keys436}. In particular a key is counted at most once, regardless of how many placements realize it.

\begin{lemma}[Inserting positive powers]\label{lem:insert440}
From an admitted key $(w,c)$ at $n$ one obtains an admitted key at $n+4$ by inserting three plus signs anywhere in $w$ and replacing $c$ by $c+1$. When $n\equiv1\pmod4$ and $n\ge5$, one can also insert one plus sign and replace $c$ by $c+2$ to obtain an admitted key at $n+2$.
\end{lemma}
\begin{proof}
Take the new powers sufficiently separated for both lengths. Erasing the inserted powers leaves the old signed sum $N$, with both leading powers retained. By the stability argument of Corollary~\ref{cor:keys436}, use an old placement for these powers. Work toward the continuation, keeping the old long segment and its join to the old virtual endpoint. Make this endpoint the first new long branch at scaled index $N$.

For three inserted magnitudes $P,Q,W$, use the four scaled indices
\[
 N,\ N+P,\ N+P+1,\ N+P+1+Q
\]
and join by $W$ to the new virtual endpoint. The four-branch table in Theorem~\ref{thm:sharp428}, translated by $2N+1$, fills precisely the new columns through $N+P+1+Q$ for either sign. For one inserted magnitude $W$, use $N,N+2$ and join by $W$, using the separation-two table of Theorem~\ref{thm:count426}. In either case fill any remaining columns with ordinary short branches. The new positions start at $2N+1$ and the alternating order continues across the boundary. The change of the virtual index is respectively $P+Q+W+1$ or $W+2$.

Rebuild the initial short traversal using Lemma~\ref{lem:holes429}, deleting omissions and all listed long indices except the first in spine order. There are boundedly many deletions for fixed $n$. The other endpoint can be chosen simultaneously outside both forbidden sets, giving common output when required. This argument needs no size ordering between an inserted power and the old interior powers.
\end{proof}

\begin{theorem}[Recurrence with excluded keys as state]\label{thm:rec440}
Start with $C_1=1$, $C_3=5/2$, $C_5=7/24$, and
\[
 E_3=\varnothing,\qquad E_5=\{((-1,1),1)\}.
\]
For odd $m\ge7$ start with $R_m=K_m$ and remove any key $(w,c)$ satisfying at least one of the following tests.
\begin{enumerate}
\item Erasing some three plus signs in $w$ gives $v$ with $(v,c-1)\in K_{m-4}\setminus E_{m-4}$.
\item If $m\equiv3\pmod4$, erasing some one plus sign gives $v$ with $(v,c-2)\in K_{m-2}\setminus E_{m-2}$.
\item The rank selection of Lemma~\ref{lem:rank438} succeeds for some allowed representation of $c$.
\end{enumerate}
For the remaining keys use the single-length test of Corollary~\ref{cor:keys436}, retaining in $E_m$ just the failures. For $n=m-4$, $s=s_n$ and $\Delta=1+\delta$, the exact update is
\[
 \boxed{\displaystyle
 C_{n+4}=\frac{8 C_n}{(s+1)(s+2)(s+3)}
 +\frac{2^{s+1}\Delta+8|E_n|-|E_{n+4}|}{(s+3)!}.}
\]
The same rule with the negative test computes $C_{n,-}$.
\end{theorem}
\begin{proof}
The starting values follow from Corollary~\ref{cor:values429} and Theorem~\ref{thm:five430}. Lemmas~\ref{lem:insert440} and~\ref{lem:rank438} prove every removal sound. For the rank test, the attainable number of positive selections ranges from the deficiency for minus signs to $b$ minus the deficiency for plus signs, by Corollary~\ref{cor:short438}, using the parameters of $m$. Corollary~\ref{cor:keys436} makes the remaining test finite and gives
\[
 s_n!C_n=2^{s_n-2}|D(n)|-|E_n|.
\]
Now $s_{n+4}=s+3$ and $|D(n+4)|=|D(n)|+\Delta$. Subtraction gives the update. Only the excluded sets for the previous two odd orders need to be carried forward. This is a recurrence with auxiliary sets and a residual decision step, not a closed scalar recurrence.
\end{proof}

\begin{corollary}[Scalar asymptotic recurrences]\label{cor:asymrec440}
As $b\to\infty$, for either sequence,
\begin{align*}
 \frac{C_{4b+3}}{C_{4b+1}}
 &=\frac{2(2b+5)}{(b+1)(3b+2)}
 \left(1+O(e^{-b/432})\right),\\
 \frac{C_{4b+5}}{C_{4b+3}}
 &=\frac{4(b+2)}{(2b+5)(3b+3)(3b+4)}
 \left(1+O(e^{-b/432})\right).
\end{align*}
\end{corollary}
\begin{proof}
By Theorem~\ref{thm:exp438}, $C_n$ equals $2^{s_n-2}|D(n)|/s_n!$ times $1+O(e^{-b/432})$. Divide successive estimates.
\end{proof}

\begin{theorem}[Twenty-one consecutive long arms]\label{thm:twentyone440}
At shift zero with intact continuation,
\[
 \boxed{\displaystyle C_{21}=C_{21,-}=\frac{96650}{16!}
 =\frac{1933}{418455797760}.}
\]
\end{theorem}
\begin{proof}
The following are successive counts in Theorem~\ref{thm:rec440}, applying the three removal tests in the stated order. The last column counts admitted keys.
\[
\begin{array}{c|rrr|rr|r}
 m&\text{four}&\text{two}&\text{rank}&|R_m|&|E_m|&s_m!C_m\\\hline
 7&5&11&22&18&0&56\\
 9&31&0&31&34&5&91\\
 11&294&56&118&108&4&572\\
 13&597&0&171&256&34&990\\
 15&4107&135&585&805&40&5592\\
 17&7398&0&986&1856&237&10003\\
 19&43217&299&3623&6109&327&52921\\
 21&77412&0&6934&13958&1654&96650
\end{array}
\]
The implementation in \texttt{anc/binary440} uses the preceding certified lists through order 19. At order 21 there are fourteen free signs and five signed units. Of the residual keys, 11095 have common rows and 1209 have separate pairs of rows. The verifier checks the format of Theorem~\ref{thm:seventeen437} with fourteen signs, correction, mode and vectors in the basis $(1,x_1,\ldots,x_{16})$. Each row has twenty nonzero long indices, ten triples and eleven terminal indices. The coefficient bound eight ensures exact comparisons at separations at least 256. All spine and arm differences, interval assignments and omitted positions are checked. The fifteen separated pairs of excluded positive indices give the initial traversal with $N-31$ short branches. The split rules of Theorem~\ref{thm:seventeen437} give output $2N-1$ for both signs.

The verifier subtracts the certified keys from $R_{21}$. At corrections $-5,-3,3,5$ the respective remaining counts are $494,15,41,1104$. For each such key the order recursion of Lemma~\ref{lem:gap437} fails for every choice of five units summing to the correction. This rules out even the negative order. The tests use \texttt{verify440.py} and \texttt{gap.cpp}, with an independent implementation of the exclusions in \texttt{independent.py}. Thus the update gives $8\cdot10003+2^{14}+8\cdot237-1654=96650$.
\end{proof}

\subsection{A Pascal recurrence for forced exclusions}

Keep the notation of Theorem~\ref{thm:rec440}. Put $m=s_n-2=3b-1+\delta$ and $e_n=|E_n|$. We obtain a recursively computable part of $e_n$ without constructing placements or running a search over permutations.

\begin{lemma}[Interchanging neighboring segments]\label{lem:swap441}
In a circular word on $L,R,0$, interchanging two adjacent nonempty segments changes the number of circular $RL$ adjacencies by at most one. If the two segments exhaust the word there is no change.
\end{lemma}
\begin{proof}
In the latter case the interchange is a rotation. Otherwise cut the circle into the two segments and their nonempty complement. Internal adjacencies are unchanged. Among the three joins the count is the size of the intersection of the set of ends labeled $R$ with the set of ends followed by a start labeled $L$. The two set sizes $u,v$ stay fixed and the intersection lies between $\max(0,u+v-3)$ and $\min(u,v)$, which differ by at most one.
\end{proof}

\begin{lemma}[The extra cluster]\label{lem:extra441}
For $n=4b+3$ and $b\ge1$, a leading negative key passes the gap test of Lemma~\ref{lem:gap437} with one additional cluster at a boundary of the $b$ fours. Write $g$ for $c$ minus the sum of the $b$ units. Allow $g=0,\pm1,\pm2$. The extra symbol is either $L$ or $R$ for $|g|=1$ and may be taken unmarked for $g=0$ or $|g|=2$.
\end{lemma}
\begin{proof}
When zero is first this is the isolated pair of Theorem~\ref{thm:rigid436}, with exactly the argument of Theorem~\ref{thm:nineteen439}. When zero is second, let $z$ precede it and let $u$ be the unmatched index after zero. Then $z$ is dyadic and is paired with $u$. Thus $u$ differs by at most two from a sum of at most two signed powers. If a complete four precedes $u$ after zero, the partial sum giving $u$ contains at least four separated large powers. This is impossible. Indeed group these terms, the two comparison powers and a marker at exponent zero as in Theorem~\ref{thm:rigid436}. Use a fixed grouping gap large enough for dominance and take the original separations more than $(2n+4)$ times this gap, as permitted there. Distinct original powers remain in separate groups away from the marker. At least one such group contains no comparison term and cannot cancel, contradicting dominance of the highest nonzero group over the lower groups and the bounded correction.

Consequently $u$ is the first branch after zero and itself a large power. Two distinct powers at separation two or $|P\pm1|$ with $P$ dyadic and one power sufficiently large must have smaller power one, by parity. Hence $z=1$. It lies below every cluster after zero and cannot separate two of their arrows. No two nonzero long indices differ by three, so the omission argument for each four still applies. Omitting the extra constraints of the pair $z,u$ leaves the unmarked symbol for $u$. This proves necessity even if we allow this symbol at every block boundary.
\end{proof}

\begin{theorem}[Pascal lower bound]\label{thm:pascal441}
For $b\ge1$ and $c\in D(n)$ put
\[
 h_c=\begin{cases}
 (|c|-1)_+&\delta=0,\\
 (|c|-2)_+&\delta=1,\ c\not\equiv b\pmod2,\\
 (|c|-4)_+&\delta=1,\ c\equiv b\pmod2.
 \end{cases}
\]
Here $x_+=\max(x,0)$. Form $P(0,0)=1$, with entries outside the triangle zero, and
\[
 P(j,i)=P(j-1,i-1)+P(j-1,i)\quad(j\ge1).
\]
For either exclusion sequence,
\[
 \boxed{\displaystyle
 e_n\ge B_n:=\sum_{c\in D(n)}
 \left(\sum_{i=0}^{h_c-1}P(m,i)+
 \mathbf1_{c>0}P(m-1,h_c-1)\right).}
\]
In particular $C_n,C_{n,-}\le(2^m|D(n)|-B_n)/s_n!$.
\end{theorem}
\begin{proof}
Ignore the two global endpoints and consider only the interior clusters in spine order. Their consecutive differences, ignoring bounded corrections, use the large powers except the first and last steps. These two steps must both be positive by the interior bounds. Thus the counts of positive and negative steps between interior clusters equal those in the free word, although their ranks may differ.

Let $d$ be the sum of the units in the fours. On a circle of fours, each positive four has symbols $R0L$, each negative four $L0R$. The number of circular $LR$ joins is the number of consecutive positive fours, at least $d$. Likewise there are at least $-d$ circular $RL$ joins. Inserting one symbol $L$ or $R$ cannot destroy an adjacency of either kind without replacing it. Inserting an unmarked symbol costs at most one. By Lemma~\ref{lem:extra441}, $d=c-g$, where odd $g$ has magnitude one and even $g$ has magnitude at most two.

In increasing numerical order the interior clusters have at most one circular $RL$, since only the closing join can offend. Start with spine order and the recursive splits at the largest steps from Lemma~\ref{lem:gap437}. At each negative node interchange its two child segments, working from the bottom up. This produces numerical order. For $c<0$ Lemma~\ref{lem:swap441} therefore requires at least $h_c$ negative signs. For $c>0$ start instead with reversed spine order, interchanging at the positive nodes. The initial $RL$ count is now the original $LR$ count. Thus at least $h_c$ positive signs are required.

There is an additional restriction for $c>0$. If the largest free sign is positive, the three greatest powers are positive. At least one survives removal of the two end steps, so the root split of the interior list is positive. Its interchange is a rotation and cannot reduce the count. Hence exactly $h_c$ plus signs cannot suffice in this case. Counting words with too few signs of the required kind gives the first sum. Counting words with exactly $h_c$ plus signs and final sign positive gives the disjoint second term.
\end{proof}

\begin{corollary}[Size of the forced contribution]\label{cor:scale441}
As $b\to\infty$,
\[
 B_{4b+1}\sim\frac{14}{9}\binom{3b-1}{b},\qquad
 B_{4b+3}\sim\frac73\binom{3b}{b}.
\]
In particular both exclusion sequences grow at least on the scale $(27/4)^b/\sqrt b$.
\end{corollary}
\begin{proof}
Pair $c$ and $-c$ for $c>0$. Write $h_c-1=b-j$ for a contributing pair. For $\delta=0$, $j=2,4,6,\ldots$ up to $b$. For $\delta=1$ the two parities interlace to give $j=2,3,4,\ldots$ up to $b$. Divide by $\binom{m}{b}$. For fixed $j$ the ratio $\binom{m}{b-j}/\binom{m}{b}$ tends to $2^{-j}$ and is at most $2^{-j}$ by successive ratios. Thus each paired contribution tends to $(4+2/3)2^{-j}$, using $\binom{m-1}{b-j}/\binom{m}{b-j}\to2/3$. The geometric bound permits summation, giving the stated constants. Apply Stirling's formula.
\end{proof}

\begin{theorem}[Twenty-three consecutive long arms]\label{thm:twentythree441}
For $Y^{23}X^d$ at shift zero with intact continuation,
\[
 \boxed{\displaystyle C_{23}=C_{23,-}=\frac{489055}{17!}
                         =\frac{13973}{10162497945600}.}
\]
\end{theorem}
\begin{proof}
The three successive tests of Theorem~\ref{thm:rec440} remove $416989$, $480$ and $26632$ keys from $491520$. Of the $47419$ remaining keys, $42779$ have common certificate rows and $2175$ have separate pairs of rows. In \texttt{anc/binary441} the verifier uses the format of Theorem~\ref{thm:seventeen437} with fifteen free signs, correction and mode, followed by twenty-two nonzero long indices, eleven triples and twelve terminal indices. Coefficients in the basis $(1,x_1,\ldots,x_{17})$ have magnitude at most twelve. For ratios and initial power at least 256 the total lower contribution in a difference is at most $24/255$ of the highest differing scale. The verifier checks all required dyadic differences, omissions, spine and interval assignments. Fifteen pairs and one triple are excluded from the initial traversal, giving $N-34$ short branches by Theorem~\ref{thm:eleven433}. The split rules give common output $2N-1$.

The complement is checked by the recursive gap test with Lemma~\ref{lem:extra441}, allowing every choice of the five unit signs, extra symbol and insertion site. The counts are
\[
\begin{array}{c|rrrrrrrr|r}
 c&-7&-6&-5&-4&4&5&6&7&\text{total}\\\hline
 \text{excluded}&123&602&1&16&44&3&1368&308&2465
\end{array}
\]
The programs \texttt{verify441.py} and \texttt{gap.cpp} check the whole complement. Of these exclusions, $1898$ follow directly from Theorem~\ref{thm:pascal441}. The other $567$ also have an independent string recursion in \texttt{independent.py}. Subtracting $2465$ gives the numerator.
\end{proof}

For comparison the certified counts split as follows.
\[
\begin{array}{c|rrrrrrrrrr}
 n&5&7&9&11&13&15&17&19&21&23\\\hline
 B_n&0&0&3&3&25&31&182&253&1269&1898\\
 e_n-B_n&1&0&2&1&9&9&55&74&385&567
\end{array}
\]
The remainder still requires additional tests. The Pascal recurrence alone does not determine $e_n$.
\subsection{A prefix bound with two parity corrections}

Keep $b\ge1$, $m=s_n-2$ and $h=h_c$ from Theorem~\ref{thm:pascal441}.
For $c\ne0$ read the free signs in decreasing order of magnitude, writing a one for a sign agreeing with $c$ and a zero otherwise. Let $q$ count ones, $d=q-h$, and $t=2d+2\mathbf1_{c<0}$. At $c=0$ take plus signs as ones.

\begin{theorem}[Prefix and parity restrictions]\label{thm:prefix442}
For either sequence a key is excluded if $d<0$, or if $d\ge0$ and any of the following holds.
\begin{enumerate}
\item Some prefix has more than $t$ ones in excess of zeros.
\item $d$ is odd and the word begins with $t$ ones.
\item $\delta=0$, $c=b$, $d$ is odd and all ones precede all zeros.
\end{enumerate}
\end{theorem}
\begin{proof}
Use the necessary negative gap test of Lemmas~\ref{lem:gap437} and~\ref{lem:extra441}. Delete the two global endpoints. For $c<0$ read the remaining spine backwards, so that a favorable step is always positive in the chosen direction. Denote this list of interior symbols by $W$. The two deleted steps were positive in the original direction. Thus $q$ counts the positive steps of $W$.

Suppose first $h>0$. Let $B$ count linear $LR$ joins in $W$, let $y_0$ indicate that $W$ starts in $R$, and let $x_*$ indicate that it ends in $L$. Put $U=2-y_0-x_*$. Then
\[
 B\ge h+U.
\]
Indeed, padding by $L$ on the left and $R$ on the right gives score $B+y_0+x_*$. Before inserting any extra symbol, $b$ copies of $R0L$ score $b+1$. Each replacement by $L0R$ loses at most two. Thus the score is at least $1+\operatorname{sgn}(c)(c-g)$, where $g=0$ for $\delta=0$. An extra arrow costs nothing and an unmarked symbol costs at most one. For $\delta=1$ the parity of $c-b$ determines whether $|g|=1$ or $|g|\le2$ is even. In each case the resulting score is at least $h+2$.

Cut at the $k$ largest interior steps, of which $a$ are positive. The $k+1$ pieces are consecutive intervals in numerical order by dominance, possibly permuted. At cut $i$ in spine order let $x_i$ indicate an $L$ immediately before it and $y_i$ an $R$ immediately after it. Write $H=\sum_{i=1}^k x_i y_i$.
Arrange the pieces in their numerical order, initially reversing each piece internally. They contain $B-H$ internal $RL$ joins. Their starts in $R$ and ends in $L$ number $\sum_i(x_i+y_i)+2-U$ together. Two such marks can be exposed and each of the $k$ joins can absorb one without conflict. Every further mark forces an $RL$.

By the recursive splitting of Lemma~\ref{lem:gap437}, the remaining $q-a$ positive steps suffice to sort inside the pieces by adjacent segment interchanges from the reversed order. Each removes at most one linear $RL$ by Lemma~\ref{lem:swap441} applied with a neutral symbol closing the word. Hence
\[
 q-a\ge h+U-H+\max(0,2H-k-U)
 =h+\max(U-H,H-k)\ge h-\lfloor k/2\rfloor .
\]
Taking $k=0$ gives $d\ge0$, and every interior prefix in descending magnitude satisfies $2a-k\le2d$.
For $c>0$ the interior word comes from prepending two ones to the free word and deleting two ones anywhere. This can only increase prefix counts at fixed length. For $c<0$ prepend two zeros and delete two zeros. Each free prefix then gives an interior prefix with excess lowered by at most two. This proves the first restriction.

Suppose $k=2l$ and $2a-k=2d$. Equality forces $U=0$, $H=l$, and $\sum_i(x_i+y_i)=2H$ by the mark count. Thus $x_i=y_i=z_i$, say. Set $z_0=z_{k+1}=1$. Reversed piece $i$ has start and end indicators $z_i,z_{i-1}$. Both exposed ends are marked and each join has exactly one mark.

If $c>0$ and the free word starts with $2d$ ones, take $k=2d$. The pieces occur in spine order. Hence $z_0=z_1=1$, $z_{i-1}+z_{i+1}=1$ for $1\le i\le k$, and $z_k=z_{k+1}=1$. The repeating pattern $1100$ forces $d$ even.

If $c<0$ and the word starts with $2d+2$ ones, both prepended zeros must survive by the interior bound. Take $k=2d+4$. The two largest steps are negative in the chosen direction and both deleted endpoint steps are smaller than every cut step. The oriented spine goes from $N$ to zero. Its first cut step must be negative, since otherwise dominance puts the next cluster above $N$. Likewise its last cut step must be negative or the preceding cluster lies below zero. Thus the numerical piece order is $k+1,2,3,\ldots,k,1$. The joins give
\[
 z_k+z_2=z_{k-1}+z_1=1,\qquad
 z_{i-1}+z_{i+1}=1\quad(2\le i\le k-1).
\]
The odd and even subsequences of $z_1,\ldots,z_k$ each alternate cyclically. Their length $d+2$ is even.

When $h=0$, $d=q$ makes the first two restrictions vacuous. For the third restriction, including $h=0$, the spine consists of $b$ copies of $R0L$. The $q$ largest interior steps are positive and the rest negative. Cutting at these $q$ steps leaves pieces in spine order, each reversed internally. Every boundary $LR$ must be cut. A block with just one internal cut would yield $RL0$ or $0RL$ since both its outer boundaries are exposed or cut. Thus $q-(b-1)=d$ is even.
\end{proof}

\begin{corollary}[Counting the forced keys]\label{cor:count442}
Use $P$ from Theorem~\ref{thm:pascal441}, zero also for negative row indices. For each $c$ put
\[
\begin{aligned}
 F(n,c)={}&\sum_{q=0}^{h-1}P(m,q)+\sum_{q=h}^m P(m,q-t-1)\\
 &+\sum_{\substack{h\le q\le m\\d\ {\rm odd}}}
 \left(P(m-t,q-t)-P(m-t,q-t-1)
 +\mathbf1_{\{\delta=0,\ c=b,\ q<t\}}\right).
\end{aligned}
\]
Here $d,t$ vary with $q$. Then $e_n\ge F_n:=\sum_{c\in D(n)}F(n,c)\ge B_n$.
\end{corollary}
\begin{proof}
For $q\ge h$ the final excess $2q-m$ is at most $t$ since $2h\le m$. Interchange zeros and ones through the first hit of $t+1$. The resulting word has $q-t-1$ ones and ends at or below $-t-2$, so the inverse reflects through the first hit of $-t-1$. For a prefix of $t$ ones the remaining walk must stay at or below its starting level. The same reflection at level one gives the difference in the last sum. The all-ones-first word adds exactly one further key when the indicated conditions hold. The previous Pascal exclusions are included by taking $q<h$ or $c>0$, $q=h$ with first bit one.
\end{proof}

The check in \texttt{anc/binary442/law.py} compares the actual sets of keys with the certified exclusions and independently evaluates the sums.
\[
\begin{array}{c|rrrrrrrrrr|rr}
 n&5&7&9&11&13&15&17&19&21&23&25&27\\\hline
 F_n&1&0&5&4&34&40&237&327&1654&2465&11379&17855
\end{array}
\]
Through $23$ the sets coincide, including all $567$ additional keys at $23$. At $25$ direct enumeration of the prefix conditions over $917504$ keys confirms the sum, giving
\[
 C_{25},C_{25,-}\le\frac{906125}{19!}.
\]
The count $(2^m|D(n)|-F_n)/s_n!$ gives both constants whenever every surviving key admits a common placement. This condition requires a separate construction.

\subsection{A construction for the extreme positive correction}

Let $n=4b+1$, $b\ge1$, and $c=b$. Write $k$ for the number of negative free signs among the $m=3b-1$ signs, which we read in decreasing magnitude.

\begin{theorem}\label{thm:extreme443}
The following conditions suffice for a common placement.
\begin{enumerate}
\item $k$ is even, $k\le b+1$, and the first $\max(0,k-2)$ signs are positive.
\item $k$ is odd, $k\le b$, the first $k-1$ signs are positive, and some negative sign precedes a positive sign.
\end{enumerate}
In particular, if all positive signs precede all negative signs, a common placement exists exactly when $k$ is even and $k\le b+1$. For $k\le2$ the prefix and parity restrictions are sufficient in every sign order.
\end{theorem}
\begin{proof}
For $k=0$ apply Lemma~\ref{lem:rank438}. Otherwise set $a=k-1$ for even $k$ and $a=k$ for odd $k$. Reserve the largest $a-1$ free powers as positive connectors. Keep all $k$ negative powers and enough additional positive powers to retain $3a-1$ free powers altogether. For odd $k$ keep a positive power $P$ smaller than a negative magnitude $V$, possible since no reserved connector can be such a $P$. We shall construct $a$ fours with correction $a$. The discarded $3(b-a)$ positive signs can then be restored in triples by Lemma~\ref{lem:insert440}.

Take the two leading powers $X>Y$ as final and initial steps respectively. Within each four use
\[
 A,\quad B=A+U,\quad C=B+1,\quad D=C+W.
\]
A descending four uses two negative steps $U,W$, an ascending four two positive steps. For even $k=2j$ alternate descending and ascending fours, starting and ending with a descending four. For odd $k=2j+1$ use $j$ repetitions of a descending and an ascending four, then one final mixed four with $U=P$, $W=-V$. The numbers of unreserved positive steps needed are respectively $2j-2$ and $2j+1$, precisely the numbers retained after reserving connectors.

Start at $A_1=Y$ and set $A_{i+1}=D_i+Z_i$ for the reserved connectors $Z_i$ in any order. Each dominates the sum of all internal magnitudes and units. Hence the fours occur in their listed order numerically, and all their indices lie between zero and $X-1$. The sorted orders within a four are
\[
 (D,B,C,A),\qquad (A,B,C,D),\qquad (D,A,B,C)
\]
for descending, ascending and mixed respectively.

Use triples $(A,A+1,C)$ and $(D,D-1,B)$ as in Lemma~\ref{lem:rank438}. Their odd neutral indices are $A,D-1$. Send the initial neutral of index $-1$ to $Y-1$. In the following table the terminal columns correspond to the two triples in order.
\[
\begin{array}{c|cc}
 & A & D-1\\\hline
 \text{descending}& B & D\\
 \text{ascending}& B & A_{i+1}-1\\
 \text{mixed}& A+2P & B
\end{array}
\]
The terminal differences in magnitude are $|U|,1$ in the first row, $U,Z_i$ in the second and $2P,V$ in the third. Every ascending four has a successor.

To check the gaps, each descending or mixed four receives $A-1$ from the preceding ascending four or from the initial neutral. In a descending four the five gaps immediately before $D$, between the four indices, and immediately after $A$ receive respectively
\[
 D-1,\ D,\ B,\ A-1,\ A.
\]
In a mixed four the corresponding list is $D-1,A-1,A,B,A+2P$, where $A+2P$ lies above $C$ and below $X-1$ by separation. In an ascending four the three internal gaps receive $A,B,D-1$, and its two exterior gaps are already served by its neighbors. Thus every gap is served exactly once, including the last one ending at $X-1$ or at the reduced virtual endpoint $N=D_a+X$. The separated pairs and the adjacent short assignments of Theorem~\ref{thm:thirteen434} now give both signs with common output.

Finally suppose all positive signs precede all negative signs. Then $q=3b-1-k$, $d=2b-k$. Theorem~\ref{thm:prefix442} requires $d\ge0$, $q\le2d$ and $d$ even. These imply $k\le b+1$ and $k$ even, exactly the first construction in this order. For $k=1$ every other order has a negative sign before a positive sign. This proves the last assertion as well.
\end{proof}

\subsection{Arbitrary sign orders for the central corrections}

\begin{theorem}\label{thm:central444}
Let $b\ge1$ and use $h_c$ from Theorem~\ref{thm:pascal441}. For every $c\in D(n)$ with $h_c=0$, every free word admits a common placement except the single excluded key at $n=5$ of Theorem~\ref{thm:rec440}. In particular the characterization holds without any ordering hypothesis for the following corrections.
\[
\begin{array}{c|c|l}
\delta&b&c\\\hline
0&\text{even}&0\\
0&\text{odd}&\pm1\\
1&\text{even}&0,\pm1,\pm2,\pm4\\
1&\text{odd}&0,\pm1,\pm2,\pm3
\end{array}
\]
\end{theorem}

\begin{proof}
We first describe groups of consecutive blocks that work independently of the signs of the powers assigned to them. A group with sorted long indices $l_1<\cdots<l_f$ fills preceding gaps if its odd neutral and assigned terminal indices occupy exactly one place each in
\[
 (-\infty,l_1),\ [l_1,l_2),\ldots,[l_{f-1},l_f).
\]
For following gaps replace the first interval by $[l_f,\infty)$. All exterior assignments below stay within a bounded multiple of the largest internal power or of one if there is no such power.

Use the triples of Lemma~\ref{lem:rank438}. A four of unit $e$ has odd neutral indices $A+(e-1)/2,D-(e+1)/2$. A pair of signed step $g$ and sorted indices $u<v$ has odd neutral index $u-1$ for $|g|=1$ and $u$ for $|g|=2$. A pair alone fills preceding gaps by terminals $u$ and $u-1$ respectively. The following additional groups fill preceding gaps for every word of the indicated length. Block entries may be permuted, with $\pm1$ denoting units of fours and $\pm2$ denoting pairs.
\[
\begin{array}{c|r|r}
\text{blocks}&\text{large steps}&\text{words}\\\hline
(1,-1)&5&32\\
(1,2)&3&8\\
(-1,-2)&3&8\\
(1,1,-2)\ \text{or}\ (-1,-1,2)&6&64
\end{array}
\]
Here is a reproducible finite verification of this table, implemented in \texttt{anc/binary444/local.py}. Use signed magnitudes $256^i$ for $1\le i\le m'$ with $m'$ the middle column. Starting at zero permute the signed steps into the two large positions per four and the joins between blocks. Form the long indices and the neutral indices above. For each index $z$ its gap number is the number of long indices at most $z$. Require distinct neutral gap numbers below $f$. For each neutral index $z$ try terminals
\[
 z\pm1,\quad z\pm2,\quad z\pm256^i,\quad z\pm2\cdot256^i .
\]
Match the neutrals to the remaining gap numbers below $f$ by augmenting paths. The program checks the resulting gap list against $0,\ldots,f-1$. Each successful comparison is valid with the encoded powers replaced by the actual separated powers, since differences have coefficients of magnitude at most three on the powers and constant term of magnitude below sixteen. The table also works for following gaps by reflecting long indices $j\mapsto-j$ and odd indices $z\mapsto-z-1$, using the negated word and negated block entries before reflection. This preserves the triple differences and interchanges the gap conventions.

To combine $r$ groups reserve the largest $r-1$ available steps for their joins. A join dominates all internal offsets, and the largest intervening join determines the relative order of two groups. Thus groups are disjoint numerical intervals in the sense that no other group interleaves their indices. All exterior assignments stay in the adjacent gaps. If all groups fill preceding gaps their union does too, and likewise for following gaps.

For $\delta=0$ use opposite pairs of fours and leave one single four if $b$ is odd. For $\delta=1$ and odd $b$, write $c=e+g$ with $e=\pm1$ and $g\in\{\pm1,\pm2\}$, leaving one single four and using the pair alone as a group. For even $b$ and $\delta=1$, use the last table row for zero, the pair alone for $|c|=1,2$, and the group $(e,2e)$ with a single four of unit $e$ for $c=4e$. In each case take the remaining fours in opposite pairs.

Write $X>Y$ for the leading powers. Except where specified take $Y$ first and $X$ last. With only groups, fill preceding gaps and send the initial neutral of index $-1$ to $X/2-1$ to fill the final gap. With a single four left over and no groups we have $n=5$, already decided. Otherwise let $M$ be the largest free magnitude. The free steps comprise two steps of the single four, a connector to the grouped part, and all steps of that part.

Suppose some free step of sign $e$ has magnitude below $M$. For $e=1$ put the single four first, use this step for $B-A$ and the signed step of magnitude $M$ for $D-C$. Use the largest remaining free magnitude as connector in both cases, so even exterior assignments of the groups cannot cross the single four. The grouped part beyond $D$ stays within $M/8$ of $D$. Hence $A,B,C$ are consecutive numerically. For $e=-1$ put the single four last, take the chosen step for $D-C$ and the step of magnitude $M$ for $B-A$. Now $D,C,B$ are consecutive. In either case apply the single-four rule of Lemma~\ref{lem:rank438} and fill preceding gaps in the grouped part, reserving $X/2-1$ as before. In detail, the distinguished indices of the single four are $A-1,A,B,D-1$ for $e=1$ and $A-1,C,D-1,D$ for $e=-1$. Each serves the gap immediately before its respective long index, even if the grouped part lies between the isolated index and the consecutive three.

It remains to handle words in which only the largest free step can have sign $e$.
For $e=1$ start the single four at $A=Y$ with two negative steps below $M$, and use the signed step of magnitude $M$ as connector. The sorted order is $D,B,C,A$. Use $-1\mapsto Y-1$, $A\mapsto B$, $D-1\mapsto D$. Together with the neutrals these cover both exterior gaps and all internal ones. For a negative connector the groups lie below $D$ and fill preceding gaps. For a positive connector they lie above $A$ and fill following gaps.

For $e=-1$ let $Z$ be the second largest free magnitude. Start at $A=Z$ by a positive step, put $B=A+Y$, $C=B-1$, and $D=C+W$ with $W$ any smaller positive free step below $Z$. Use the signed step of magnitude $M$ as connector. The sorted order is $A,C,B,D$. Use
\[
 -1\mapsto Y-1,\qquad A-1\mapsto C,\qquad D\mapsto D-1.
\]
For a positive connector the groups lie above $D$ and fill following gaps. For a negative connector the groups lie strictly between $A$ and $Y-1$, since their indices equal $Y-M$ up to an error smaller than $M/8$. They fill preceding gaps there, leaving $Y-1$ in the last gap before $C$. In both cases the neutrals $A-1,D$ cover the exterior gaps of the four.

All indices are strictly interior apart from the initial zero, and the final step $X$ gives $N$ with the required correction. The last distinguished index is below $X-1$. The separated runs and short assignments of Lemma~\ref{lem:rank438} therefore apply with endpoints $N$ and $X-1$, giving common output $2N-1$.
\end{proof}

\subsection{A reduction for fixed positive $h_c$}

\begin{theorem}\label{thm:three445}
For every odd chain length $n\ge5$ and every $c\in D(n)$ with $h_c\le3$, a key admits a common placement if and only if it survives Theorem~\ref{thm:prefix442}. Thus at each such correction the number of admitted keys is $2^m-F(n,c)$ for both sequences, independently of the ordering of the free signs.
\end{theorem}

We give a reduction whose size depends only on $h_c$. The reduction applies also for larger values, but its finite sufficiency checks below are only for $1\le h_c\le3$.

\begin{lemma}[Retaining a bounded number of signs]\label{lem:retain445}
Put $a=h_c+1\ge2$, $e=\operatorname{sgn}(c)$ and $p=3a$. Suppose $m\ge p$ and the key survives Theorem~\ref{thm:prefix442}. Read the signs in decreasing magnitude and call $e$ favorable. For some $0\le r\le a$ one can keep the first $p-r$ signs and then select $r$ favorable signs from the rest so that the resulting word passes the count, prefix and initial-run tests with $h=a-1$. Choose the least $r$ for which the formal word with $r$ favorable signs appended passes these tests.
\end{lemma}
\begin{proof}
At $r=a$ let $s$ count favorable signs in the retained prefix. Then $d=s+1$, so $t\ge2s+2$. The retained prefix has excess at most $s$ and the increasing tail ends at excess $2s-a$. The initial run cannot reach $t$ since either the prefix contains an unfavorable sign or $s=2a$ and $t>3a$. Thus a least $r$ exists.

Suppose $r>0$. The previous candidate consists of the same first $p-r$ signs, one unfavorable sign and $r-1$ favorable signs, since a favorable intervening sign would give the same candidate. Its failure cannot be caused by a new excess in the appended part when $d\ge0$, since the final excess $2q-p$ is at most $t$. A forbidden initial run must also lie in the common prefix. If the actual word had at most the candidate's $q$ favorable signs, a count or prefix failure would persist. For a forbidden initial run, equality of counts preserves the failure and a smaller count lowers the threshold by at least two, giving a prefix or count failure. Hence the actual word has at least $r$ favorable signs available after the common prefix.
\end{proof}

\begin{proof}[Proof of Theorem~\ref{thm:three445}]
Necessity is Theorem~\ref{thm:prefix442}. The zero case follows from Theorem~\ref{thm:central444}. For positive $h_c$ reserve $a$ fours of unit $e$. All other blocks can be assembled into a single list with either convention for filling gaps from Theorem~\ref{thm:central444}. Indeed, for $\delta=0$ the remaining fours pair off with opposite units. For $\delta=1$ and $c\not\equiv b\pmod2$ use also the pair of step $e$. For $\delta=1$ and $c\equiv b\pmod2$ use also the group $(e,2e)$, consuming one more four. These choices give respectively $c=ae,(a+1)e,(a+3)e$. In each case the unused number of fours is nonnegative and even after taking the indicated blocks.

If the list is empty, $n=4a+1$ and $c=ae$. For $a=2,3,4$ the certified sets at $9,13,17$ coincide with the prefix exclusions by the check following Corollary~\ref{cor:count442}. Otherwise contract the list temporarily to one point $G$ in spine order. There are now $3a+2$ large steps including the two leading powers. Apply Lemma~\ref{lem:retain445} and give all discarded powers to the list, including its internal connectors. The third restriction of Theorem~\ref{thm:prefix442} does not apply when this list is nonempty.

\paragraph{The finite test.}
In increasing magnitude the retained free word consists of $r$ copies of $e$ followed by $p-r$ arbitrary signs. For $r>0$ require failure of the preceding candidate in Lemma~\ref{lem:retain445}. It suffices to check this necessary condition for minimality. The table gives the numbers checked for both choices of $e$ together.
\[
\begin{array}{c|rrrr|rr}
 a&r=0&r=1&r=2&r=3&\text{one row}&\text{paired rows}\\\hline
 2&124&4&0&0&128&0\\
 3&988&28&4&0&1019&1\\
 4&7917&187&36&4&8132&12
\end{array}
\]
There are no candidates with $r=a$ in these rows. The files \texttt{rows} and \texttt{pairs} in \texttt{anc/binary445} contain witnesses for the $9292$ patterns. The independent program \texttt{verify.py} generates the required sets directly and checks equality with the two witnessed sets.

For details of the encoding, insert a marker $M=128^{r+1}$ among the powers $128^i$, $1\le i\le p+3$, using all powers other than the marker for the retained steps. Each nonzero code $z$ represents $\operatorname{sgn}(z)2^{|z|-1}$. A row begins with $a,e$, the increasing word, $r$ and the number of fours before $G$. The remaining codes give the signed steps in spine order and then the terminal displacements from $-1$ and from the two odd neutral indices of each four in triple order. The usual triples are those of Lemma~\ref{lem:rank438}. Insert a unit $e$ between the two internal large steps of each four. At $G$ insert an unknown displacement $u$ before continuing. The final index is the sum of the signed steps plus $ae+u$. For sign zero the extra cut is this final index. For sign one it is $S=X-1$ for the largest power $X$ in a single row. In paired rows the two additional leading fields specify the sign and the code of $S+1$ (zero for sign zero).

The verifier tests $u=-M,M$. It checks strict interior bounds and distinct long and omitted indices, a valid extra cut, and exactly one distinguished index per gap of the sorted cuts, using only the retained fours and the initial branch. It checks that the order of the cuts and the gap numbers of all distinguished indices agree at the two extremes. Every cut, omission, distinguished index and the final index stay more than $2M$ from $G$ at both extremes, with unchanged side for the cuts and unchanged number of distinguished indices below $G$. In fact each index has slope zero or one in $u$, so none can cross $G$. The interval tests persist by linearity, including the half-open endpoint conventions.

\paragraph{Expanding the list.}
To justify the symbolic comparisons, let $P$ be the smallest of the top $p-r$ retained free magnitudes. Take the actual marker $M=P/128$. All discarded magnitudes and the $r$ lower retained magnitudes are sufficiently small compared with $M$, by the allowed separation for fixed $n$. The latter $r$ magnitudes need not be consecutive in the original word. The comparison at either marker extreme uses only the ordered retained powers, the marker and constants. Terminal displacements are $\pm1,\pm2$ or signed halves, singles or doubles of retained powers. After doubling, the coefficients in the comparisons have magnitude below $32$, including the constant term for $a\le4$. Thus the largest nonzero coefficient determines the sign both in the encoding and at the actual scales.

Realize the list starting at $G$. Its entire span, omissions and assignments lie within distance $M$ of $G$ by separation, and its final displacement gives the actual $u$. Both conventions have the same displacement, since the sum of units and pair steps is fixed. If $G$ lies between two cuts, its gap contains one old distinguished index. When this index is left of $G$ use following gaps for the list, leaving the old index in the gap before its first long index. When it is right of $G$ use preceding gaps instead. If $G$ lies above the last cut in sign one, use preceding gaps, leaving no distinguished index beyond the new last cut. These exhaust the possibilities since $G$ is strictly interior. Thus every required gap has exactly one distinguished index. The separated runs and the short-branch assignments of Theorem~\ref{thm:thirteen434} and Lemma~\ref{lem:rank438} give common output $2N-1$ even for different rows or list orders. This proves sufficiency.
\end{proof}

At $n=25$ this leaves only $c=\pm6$ outside the theorem. The reduction does not yet prove that the necessary compressed patterns always have witnesses for arbitrary $a$.
\subsection{The fourth level and the exact constant at twenty-five arms}

\begin{theorem}\label{thm:four446}
The equivalence of Theorem~\ref{thm:three445} holds also for $h_c=4$, at every odd chain length.
\end{theorem}
\begin{proof}
Take $a=5$ in the reduction of Theorem~\ref{thm:three445}. With no remaining list the assertion is exactly the comparison at $n=21$, $c=\pm5$ following Corollary~\ref{cor:count442}. Otherwise Lemma~\ref{lem:retain445} leaves fifteen free signs. The files in \texttt{anc/binary446} give the following census, counted over both choices of $e$.
\[
\begin{array}{c|rrrrrr|r}
r&0&1&2&3&4&5&\text{total}\\\hline
\text{patterns}&63566&1220&271&44&4&0&65105
\end{array}
\]
The file \texttt{rows} covers $62944$ patterns by a single row each. The file \texttt{paired} covers $2161$ further patterns with a row for each sign. The independent checker \texttt{verify.py} enumerates all required patterns and checks the entire sets for both signs, with the same displacement tests as in Theorem~\ref{thm:three445}.

For this table use radix $64$ in place of $128$, so that the marker is $64^{r+1}$ and the retained powers occupy the other seventeen positions among $64^1,\ldots,64^{18}$. The actual marker can be taken as $P/64$ with $P$ as in that proof. This change preserves all comparisons. Indeed, after doubling to clear halves, the coefficient of each power in a difference between two cuts, marks or omissions has magnitude at most ten, since each partial sum uses a power at most once and each terminal offset contributes at most twice a power. At either extreme of the displacement the marker coefficient has magnitude at most six even in the distance tests. The constant term has magnitude at most $2(5+2+4)=22$, allowing for all units, endpoint adjustments and two terminal offsets of magnitude at most two. Each bound is below $63$, so a highest nonzero coefficient dominates the lower terms. Expansion of the list now proves sufficiency. Necessity follows from Theorem~\ref{thm:prefix442}.
\end{proof}

\begin{theorem}[Twenty-five consecutive long arms]\label{thm:twentyfive446}
For $Y^{25}X^d$ at input shift zero with intact translated continuation,
\[
 \boxed{\displaystyle C_{25}=C_{25,-}=\frac{906125}{19!}.}
\]
In particular $B(T)=\frac{906125}{19!}(\log_2 T)^{19}+O((\log T)^{18})$ for both $B=A$ and $B=A_-$.
\end{theorem}
\begin{proof}
Here $b=6$, $s_{25}=19$ and $m=17$. The exclusions from Theorem~\ref{thm:prefix442}, counted by Corollary~\ref{cor:count442}, are
\[
\begin{array}{c|rrrrrrr|r}
 c&-6&-4&-2&0&2&4&6&\text{total}\\\hline
 F(25,c)&3434&156&1&0&3&399&7386&11379 .
\end{array}
\]
Theorem~\ref{thm:three445} settles the five interior columns. Both outer columns have $h_c=5$ and require separate work.

For each surviving outer key apply, in order, insertion from $21$ by Lemma~\ref{lem:insert440}, selection by Lemma~\ref{lem:rank438}, and the direct certificates below. Insertion is possible only for $c=6$, with the old correction $5$. Test every deletion of three positive free steps until the remaining word passes Theorem~\ref{thm:prefix442} at $21$, which suffices by Theorem~\ref{thm:four446}. For rank selection all six units are $e=c/6$, so the first $3i-2$ signs in increasing magnitude must contain at least $i$ copies of $e$ for $1\le i\le6$. The resulting disjoint counts are
\[
\begin{array}{c|rrrr|r}
c&\text{excluded}&\text{insertion}&\text{rank}&\text{direct}&\text{total}\\\hline
-6&3434&0&51310&76328&131072\\
 6&7386&108296&1428&13962&131072
\end{array}
\]

The file \texttt{extreme} in \texttt{anc/binary446} gives the direct witnesses. For $-6$ there are $71175$ single rows and $5153$ pairs, and for $6$ there are $7783$ single rows and $6179$ pairs. The checker \texttt{verify25.py} reconstructs the required keys independently of the search and removes every verified key once for each placement sign, requiring an empty remainder and rejecting duplicates.

A row starts with the free word as an integer (bit zero is the smallest magnitude and a set bit means positive), $c$, and the mode. Next come $25$ signed steps from zero to $N$ and $13$ signed terminal offsets. A nonzero code $z$ with $|z|-1=5i+j$, $j\in\{0,1\}$, denotes $\operatorname{sgn}(z)2^jx_i$, with $x_0=1$. Check that the second internal step of each four is $e$ and all remaining steps are precisely the nineteen prescribed signed powers. Use triples $(A,A+e,C)$ and $(D,D-e,B)$ for each four, taking the terminal offsets from $-1$ and then the odd neutral indices in triple order. Mode $-1$ uses the cut $N$, a positive mode $i$ uses $x_i-1$, and mode zero verifies both $N$ and $x_{19}-1$.

The checker uses $x_i=256^i$. All comparisons persist at sufficiently separated scales, as the constant in any difference has magnitude below $32$ and every other coefficient has magnitude below eight. It checks the eighteen separated pairs of positive long indices and omissions, the extra cut and exactly one distinguished index in each half-open gap. Hence Theorem~\ref{thm:thirteen434} gives common output $2N-1$, including when the two rows have different orders. Both sequences therefore have exactly $7\cdot2^{17}-11379=906125$ admitted keys. Apply Corollary~\ref{cor:keys436}.
\end{proof}

This establishes the prefix characterization through $25$ arms and for $h_c\le4$ at arbitrary lengths. The two outer columns at $25$ do not establish the general case $h_c=5$.
\subsection{The fifth level and twenty-seven consecutive long arms}

\begin{theorem}[The full fifth level]\label{thm:five447}
For every odd $n\ge5$ and every $c\in D(n)$ with $h_c=5$, a key admits a common placement if and only if it survives Theorem~\ref{thm:prefix442}. In particular the number of keys at this correction for each of the two sequences is $2^m-F(n,c)$. There is no restriction on the chain length or the interleaving of the free signs.
\end{theorem}
\begin{proof}
Necessity was proved in Theorem~\ref{thm:prefix442}. Put $e=\operatorname{sgn}(c)$. In the reduction of Theorem~\ref{thm:three445} retain six fours of unit $e$. For clarity the remaining blocks are as follows, with an opposite pair of fours denoting units $+1,-1$.
\[
\begin{array}{c|c|c|l}
\delta & c & \text{opposite pairs of fours} & \text{additional blocks}\\\hline
0&6e&(b-6)/2&\text{none}\\
1&7e&(b-6)/2&\text{pair of step }e\\
1&9e&(b-7)/2&\text{four of unit }e\text{ and pair of step }2e
\end{array}
\]
These are all possibilities by the definition of $h_c$ and the parity and size conditions on $D(n)$. If no blocks remain, then $n=25$ and the two outer columns in the proof of Theorem~\ref{thm:twentyfive446} give precisely the assertion, including the all-favorable-signs-first restriction.

Otherwise contract the remaining list to $G$. Lemma~\ref{lem:retain445} leaves eighteen free signs. In increasing magnitude the compressed word starts with $r$ copies of $e$, followed by an arbitrary word $v$ of length $18-r$. Use the count, prefix and initial-run tests with $h=5$ on this word. For $r>0$ also require that replacing the last of those $r$ copies by $-e$ fails these tests. This enumerates a superset of all required minimal choices, so extra patterns cannot weaken sufficiency.

\[
\begin{array}{c|rrrrrrr|r}
 e\backslash r&0&1&2&3&4&5&6&\text{total}\\\hline
 +1&252733&5355&1324&264&38&3&0&259717\\
 -1&257846&2570&586&107&14&1&0&261124\\\hline
 \text{both}&510579&7925&1910&371&52&4&0&520841
\end{array}
\]

\paragraph{Certificate format.}
The file \texttt{anc/binary447/level5.bin} gives two records per pattern. Iterate $e=1,-1$, then $r=0,\ldots,6$, then $v$ in lexicographic order with $+1$ before $-1$, skipping the words rejected by the enumeration above. Read sign zero first and sign one second. Each record consists of $35$ signed eight-bit integers in two's complement, in the following order.
\begin{enumerate}
\item A zero for sign zero or the code of $S+1$ for sign one.
\item The number of retained fours before $G$, between zero and six.
\item Twenty signed large-step codes in spine order, including the first and last steps.
\item Thirteen terminal displacement codes in the source order of Theorem~\ref{thm:three445}.
\end{enumerate}
For a nonzero code $z$ write $|z|-1=5i+j$. Its magnitude is $256^i$ for $j=0$, $2\cdot256^i$ for $j=1$, and $256^{i+1}/2$ for $j=4$. Other residues are invalid. The sign is that of $z$. The marker is $M=256^{r+1}$, and the retained powers are the remaining twenty among $256^1,\ldots,256^{21}$.

\paragraph{Verification and expansion.}
The independent checker \texttt{verify.py} in the same directory reconstructs the patterns, checks all $1041682$ records and requires the end of the file immediately afterwards. It checks the signed multiset of steps, including the two largest positive powers, and restricts offsets to signed units, twos, and halves, singles or doubles of retained powers. It reconstructs the spine with the six signed units and tests both displacements $-M,M$ at $G$. In particular the long indices and omissions have the same strict order at both extremes. The extra cut is valid, every gap receives one distinguished index, and the cut ranks of the individual distinguished indices agree at the two extremes. All cuts, omissions, distinguished indices and the endpoint stay at distance greater than $2M$ from $G$, with $0<G<N$.

As in Theorem~\ref{thm:four446}, after doubling a comparison the absolute coefficients on retained powers are at most ten, the marker coefficient is at most six, and the constant term is at most $2(6+2+4)=24$. Hence the radix-$256$ checks are exact by dominance. In the true scales use $M=P/256$ for the smallest magnitude $P$ in the upper retained prefix. The two extreme tests suffice throughout the interval by linearity and the fixed gap ranks. By the expansion argument of Theorem~\ref{thm:three445}, the discarded list fits within distance $M$ of $G$ and can fill preceding or following gaps as needed by Theorem~\ref{thm:central444}. Its displacement is unchanged by this choice. Thus the common output is $2N-1$ for both signs. The number of discarded blocks was arbitrary.
\end{proof}

\begin{theorem}[Twenty-seven consecutive long arms]\label{thm:twentyseven447}
For $Y^{27}X^d$ at shift zero with intact translated continuation,
\[
 \boxed{\displaystyle C_{27}=C_{27,-}=\frac{4438593}{20!}.}
\]
Consequently for both $B=A$ and $B=A_-$,
\[
 B(T)=\frac{4438593}{20!}(\log_2 T)^{20}+O((\log T)^{19}).
\]
\end{theorem}
\begin{proof}
Here $b=6$, $\delta=1$, $s_{27}=20$, $m=18$ and $D(27)=[-8,8]\cap\mathbb Z$. For even $c$ we have $h_c=(|c|-4)_+$, and for odd $c$ we have $h_c=(|c|-2)_+$. Thus only $c=\pm7$ require Theorem~\ref{thm:five447}. Theorems~\ref{thm:three445} and~\ref{thm:four446} cover the other fifteen corrections. Corollary~\ref{cor:count442} now counts all exclusions exactly.
\[
\begin{array}{c|rrrrrrrr|r}
 j&1&2&3&4&5&6&7&8&\text{sum}\\\hline
 F(27,-j)&0&0&1&0&174&19&4298&1020&5512\\
 F(27,j)&0&0&3&0&449&53&9411&2427&12343
\end{array}
\]
Since $F(27,0)=0$, the admitted count is $17\cdot2^{18}-17855=4438593$. Apply Corollary~\ref{cor:keys436}.
\end{proof}

The first remaining length is $29$, where $c=\pm7$ have $h_c=6$ and all other corrections are covered.
\subsection{Intervals of sign orders and the full sixth level}

We can certify many interleavings by checking two words. The key is to number powers separately within each sign. The comparison below concerns relative ranks, and does not require any bound on the number of discarded blocks.

\begin{lemma}[Intervals of interleavings]\label{lem:interval448}
Consider words with the same numbers of positive and negative free steps in increasing order of magnitude. Number the positive steps and the negative steps separately, also in increasing magnitude, appending the two leading positives to the positive list. Order the words componentwise by the positions of their positive free steps. A fixed initial segment may be prescribed, with a marker immediately after it. Suppose a linear comparison of these individually numbered magnitudes, the marker if present, and a constant is decided by its largest nonzero term. If it holds with the same comparison sign at the bottom and top of an interval, it holds with that sign throughout the interval.
\end{lemma}
\begin{proof}
Cancel equal terms by collecting coefficients. Within each sign only the largest magnitude with nonzero coefficient can decide the comparison. The marker has fixed rank relative to every numbered power, since the initial segment is fixed. The two appended powers also have fixed ranks. Thus the only possible change of deciding term is between a particular positive and a particular negative free step. As the positions of the positive steps increase componentwise, the number of negative steps before any specified positive step cannot decrease. Their relative order can therefore change only once, and if both possibilities occur, both occur at the endpoints. A comparison that is identically zero is independent of the word.
\end{proof}

\begin{theorem}[The full sixth level]\label{thm:six448}
For every odd $n\ge5$ and $c\in D(n)$ with $h_c=6$, a key admits a common placement if and only if it survives Theorem~\ref{thm:prefix442}. In particular the two sequences each admit exactly $2^m-F(n,c)$ keys at this correction, without restrictions on length or sign order.
\end{theorem}
\begin{proof}
Necessity follows from Theorem~\ref{thm:prefix442}. For sufficiency put $e=\operatorname{sgn}(c)$ and retain seven fours of unit $e$. The remaining list in Theorem~\ref{thm:three445} consists of the following blocks.
\[
\begin{array}{c|c|c|l}
\delta&c&\text{opposite pairs of fours}&\text{additional blocks}\\\hline
0&7e&(b-7)/2&\text{none}\\
1&8e&(b-7)/2&\text{pair of step }e\\
1&10e&(b-8)/2&\text{four of unit }e\text{ and pair of step }2e
\end{array}
\]
These cases follow from $D(n)$ and the three alternatives in the definition of $h_c$. The numbers in the third column are nonnegative integers. By Theorem~\ref{thm:central444} a nonempty list can fill either preceding or following gaps.

\paragraph{Required words.}
For the empty list $n=29$, $c=7e$ and the free length is $20$. Use all three restrictions including the special run for $e=1$, as well as the count condition. For a nonempty list contract it to $G$ and use Lemma~\ref{lem:retain445} with $a=7$. The free length after compression is $21$. As in Theorem~\ref{thm:five447}, take the first $r$ signs in increasing magnitude equal to $e$. Require the count, prefix and initial-run tests, and for $r>0$ require failure on replacing the $r$th sign by $-e$. This suffices to include every minimal choice of the lemma. The third restriction does not apply to the nonempty case.

The required counts for the empty list are $999382$ for $e=1$ and $1025074$ for $e=-1$. For a nonempty list they are
\[
\begin{array}{c|rr}
 r&e=1&e=-1\\\hline
 0&2033248&2067138\\
 1&34476&16990\\
 2&8962&4124\\
 3&1978&846\\
 4&349&138\\
 5&44&16\\
 6&3&1\\
 7&0&0\\\hline
 \text{total}&2079060&2089253
\end{array}
\]

\paragraph{Interval certificates.}
In \texttt{anc/binary448} the files \texttt{empty.txt} and \texttt{group.txt} give respectively $6314$ and $9655$ intervals with placement data. They may overlap. For free length $f=20$ or $21$ put $\ell=f+2$. A row consists of
\[
 \eta,\ e,\ r,\ w_0,\ w_1,\ j,\ s,\ p_0,\ldots,p_{\ell-1},\
 d_0,\ldots,d_{14}.
\]
Here $\eta=0,1$ selects the placement sign. The masks $w_0,w_1$ encode the bottom and top words of Lemma~\ref{lem:interval448}, with bit zero the smallest free magnitude and set bits positive. They have equal weight and for $f=21$ the prescribed initial $r$ signs. Thus every word in their interval has that same initial segment. Use $r=0$ for $f=20$. The value $j$ counts retained fours before $G$, or is $-1$ in the empty case.

Each $p_i$ selects the $|p_i|$th power within its sign, numbering from one. Use that signed step $P_i$ in spine order. These entries use every available step exactly once. For sign zero take $s=-1$ and cut at $N$. For sign one cut at $S=|P_s|-1$ with $0\le s<\ell$. The terminal offsets are taken from $-1$ and then from the two odd neutral indices of each four in triple order. A code $d$ has its own sign and magnitude $|d|$ for $|d|=1,2$. Otherwise, writing $|d|-3=3i+t$ with $0\le t\le2$, the magnitude is $2^{t-1}|P_i|$.

\paragraph{Why the endpoints suffice.}
At both word endpoints insert the seven units and use the triples $(A,A+e,C)$ and $(D,D-e,B)$ of each four. For a nonempty list also test both displacements $u=\pm M$ at $G$. Use powers $32^i$ for $1\le i\le22$ in the empty case. In the other case use $1\le i\le24$ with exponent $r+1$ reserved for $M$. The two largest powers are positive. The final index is $\sum_i P_i+7e+u$, with $u=0$ for the empty case.

The checker requires the same strict order of the long indices, omissions, extra cut and final endpoint at all tested corners, listing coincident cut and endpoint only once. It checks interior bounds and the validity of the extra cut. There are $30$ cuts including zero and the extra cut. The fourteen odd neutral indices and fifteen assigned terminal indices occur in the same strict order at all corners and occupy the $29$ successive half-open gaps one apiece. For a nonempty list the checker also requires $0<G<N$ and distance greater than $2M$ from $G$ for each of these indices, cuts, omissions and the endpoint, with unchanged side.

For any fixed displacement extreme, these are linear comparisons in the numbered magnitudes. In particular $|P_i|$ is a fixed numbered magnitude, and the smaller of a long index and its omission is specified by the unit sign. After doubling a difference to clear halves, the constant has magnitude at most $2(7+2+4)=26$. The coefficients on retained powers have magnitude at most ten and that on the marker at most six, including the distance tests. All bounds are below $31$, so the largest nonzero coefficient determines the sign. The half-open tests compare a specified mark to specified bounding cuts because both orders are fixed. If a weak comparison is an equality at one corner for a fixed displacement extreme, its collected coefficients vanish there by dominance, hence for every interleaving at that extreme. Lemma~\ref{lem:interval448} therefore proves the same gap conditions throughout each interval. For each word they then hold for every $-M\le u\le M$ by linearity.

At true separated scales use $M=P/32$ with $P$ the smallest magnitude in the upper retained prefix of Lemma~\ref{lem:retain445}. All lower retained and discarded powers are sufficiently small compared with $M$ for fixed $n$. The same comparisons apply. The cleared space around $G$ allows expansion exactly as in Theorem~\ref{thm:three445}. In the gap containing $G$ use following gaps when the old distinguished index is on the left and preceding gaps when it is on the right. Above the last cut use preceding gaps. The displacement is independent of this choice. In either list case the separated runs and short assignments of Theorem~\ref{thm:thirteen434} give the common output $2N-1$.

\paragraph{Coverage.}
The program \texttt{verify.cpp} checks all corner conditions and expands each interval by enumerating strictly increasing positive positions within the componentwise bounds. It records coverage separately for each $e,r,\eta$. It then enumerates the required words independently of the intervals and checks both placement signs. The missing count is zero in every row. The second checker \texttt{audit.py} repeats the corner tests at radix $256$ with arbitrary-precision integers and checks the individual gap ranks. The two signs may use different intervals and different orders. This completes the proof.
\end{proof}

\begin{theorem}[Twenty-nine consecutive long arms]\label{thm:twentynine448}
For $Y^{29}X^d$ at shift zero with intact translated continuation,
\[
 \boxed{\displaystyle C_{29}=C_{29,-}=\frac{8311067}{22!}.}
\]
In particular for $B=A$ and $B=A_-$,
\[
 B(T)=\frac{8311067}{22!}(\log_2 T)^{22}+O((\log T)^{21}).
\]
\end{theorem}
\begin{proof}
Here $b=7$, $\delta=0$, $s_{29}=22$, $m=20$ and $h_c=|c|-1$. The outer corrections require Theorem~\ref{thm:six448}, and the remaining corrections follow from Theorems~\ref{thm:three445} and~\ref{thm:four446}. The counts of Corollary~\ref{cor:count442}, also checked by direct enumeration in \texttt{audit.py}, are
\[
\begin{array}{c|rrrrrrrr|r}
c&-7&-5&-3&-1&1&3&5&7&\text{total}\\\hline
F(29,c)&23502&1387&21&0&0&59&3378&49194&77541
\end{array}
\]
Thus $8\cdot2^{20}-77541=8311067$ keys are admitted for both sequences. The assertion follows from Corollary~\ref{cor:keys436}.
\end{proof}

Together with the preceding levels this also gives the prefix characterization at $31$ arms, since $b=7$ and $\delta=1$ imply $h_c\le6$. Here $|D(31)|=19$, $s_{31}=23$ and Corollary~\ref{cor:count442} gives $F_{31}=126384$, so $C_{31}=C_{31,-}=(19\cdot2^{21}-126384)/23!=39719504/23!$. The first remaining length is $33$, with $h_c=7$ at $c=\pm8$.
\subsection{Minimal words and a construction at the positive boundary}

Use the decreasing-magnitude convention of Theorem~\ref{thm:prefix442}. Write $i_1<\cdots<i_q$ for the positions of the ones, starting at one. Call a word surviving if none of the exclusions in that theorem applies. This is a condition on signs alone.

\begin{lemma}[Canonical minimal word]\label{lem:min449}
Fix $n,c,q$ with $0\le q\le m$. If $d=q-h_c<0$ there are no surviving words. Otherwise put $t=2d+2\mathbf1_{c<0}$ and define
\[
 \ell_0=0,\qquad
 \ell_j=\max\{\ell_{j-1}+1,\ 2j-t,\ j+\epsilon_j\}
 \quad(1\le j\le q),
\]
where $\epsilon_j=1$ if $d$ is odd and either $j=t$ or $(\delta,c,j)=(0,b,q)$, and is zero otherwise.
There is a surviving word exactly when $\ell_q\le m$. The surviving vectors then form the entire componentwise interval
\[
 (\ell_1,\ldots,\ell_q)\ \le\ (i_1,\ldots,i_q)\
 \le\ (m-q+1,\ldots,m).
\]
Every survivor is reachable from the minimum by successive exchanges $10\mapsto01$ through survivors.
\end{lemma}
\begin{proof}
The excess can increase only at a one, where it equals $2j-i_j$. The two exceptional runs forbid $i_t=t$ and $i_q=q$ respectively when the corresponding index and hypotheses apply. Enforcing strict increase gives precisely the recursion. Move the last one to its target, then the penultimate one, and continue from right to left. No move violates a lower bound or crosses a previously placed one. For $q=0$ use the empty vector.
\end{proof}

This lemma reduces sufficiency to constructing the minima and proving that existence of a placement is preserved by an exchange. A fixed assignment need not persist. We first prove an existence result for a whole family of intervals by constructing each target word directly.

\begin{theorem}[Positive boundary at arbitrary levels]\label{thm:boundary449}
Let $n\ge5$ be odd and $c>0$ in $D(n)$. Suppose $q=h_c$. A common placement exists if and only if every prefix has at most as many positive as negative free signs. Thus at this value of $q$ the exact contribution to the admitted key count for either sequence is
\[
 \binom{m}{h_c}-\binom{m}{h_c-1}.
\]
In particular existence is preserved by every exchange $10\mapsto01$ in this family.
\end{theorem}
\begin{proof}
Necessity follows from Theorem~\ref{thm:prefix442} with $d=t=0$. The count follows by reflection at the first excess of one. For $h_c=0$ use Theorem~\ref{thm:central444}. Put $a=h_c+1$. Retain $a$ fours of unit $+1$, leaving the list of Theorem~\ref{thm:three445}. Explicitly, for $c=a$ in the case $\delta=0$ pair the remaining fours with opposite units. For $\delta=1$ use also a pair of step $1$ when $c=a+1$, or a group $(1,2)$ when $c=a+3$, pairing the remaining fours with opposite units. These alternatives exhaust the cases with $h_c>0$.

\paragraph{Allocation of powers.}
Use $Y$ first and $X$ last, where $X>Y$ are the two leading powers. Match the $q=a-1$ positive free magnitudes, in decreasing order, with the $q$ largest negative magnitudes in decreasing order. Write a match as $(z,H)$, meaning steps $+z,-H$. The prefix hypothesis is precisely $H>z$ in every match. Of the other negative magnitudes reserve $q+2$ as a pool and use the rest, if any, for the remaining list including one connector. Indeed the retained fours alone need $3a-1=2q+(q+2)$ free steps. Every matched negative magnitude exceeds every magnitude in the pool and in the list.

Take the smallest remaining $z$. If the largest pool member $t$ exceeds $z$, put aside $(z,H,t)$ for a single four, remove the match and $t$, and repeat. Stop when no matches remain or every remaining $z$ exceeds the entire remaining pool. If $s$ matches remain, the pool now has $s+2$ members.

\paragraph{Gap convention.}
Write a four as
\[
 A,\quad B=A+P,\quad C=B+1,\quad D=C+Q.
\]
Its sources have odd indices $A,D-1$ by the usual triples. In each construction below we give their terminal indices in this order. A primed four uses the same convention. A list of distinguished indices is written in numerical gap order. The initial part fills its internal gaps and both exterior gaps. Every later part below it fills its internal gaps and the gap immediately preceding it. In particular it does not use the gap back to the higher part. Send $-1$ to $Y-1$.

\paragraph{Initial part.}
If $s$ is even, take two pool members $u,v$, start at $A=Y$ and use $P=-u,Q=-v$ with terminals $B,D$. The increasing order is $D,B,C,A$ and the distinguished indices are
\[
 D-1,\ D,\ B,\ A-1,\ A.
\]
If $s$ is odd, take the smallest remaining match by positive magnitude, say $(z,H)$, and three pool members $u,v,w$. Use
\[
 A=Y,\quad (P,Q)=(-u,-v),\quad A'=D+z,\quad (P',Q')=(-w,-H).
\]
Since $H>z>\max(u,v,w)$, the increasing order and the terminal pairs are
\[
 D',D,B,C,A,B',C',A',\qquad (B,D),\quad(A'-1,B').
\]
The distinguished indices are
\[
 D'-1,\ D-1,\ D,\ B,\ A-1,\ A,\ B',\ A'-1,\ A',
\]
where $A-1$ comes from the initial neutral. The last spine index is the numerical minimum in both initial constructions.

\paragraph{Single fours.}
For each triple put aside earlier, descend by $H$ from the current minimum to $A$ and use $(P,Q)=(z,-t)$. The entire four is below the old minimum since $H>z$ and $t>z$. The order is $D,A,B,C$ and the terminals are $A-1,B$. The preceding and internal gaps receive
\[
 D-1,\ A-1,\ A,\ B.
\]
Again the final spine index $D$ is the new minimum.

\paragraph{Remaining list.}
If present, insert the list now. Use its largest allocated magnitude for the negative connector from the current minimum. The list lies entirely below the earlier indices and fills preceding gaps by Theorem~\ref{thm:central444}. Its span is smaller than every matched negative magnitude by separation.

\paragraph{Pairs of fours.}
The unused matches now number an even integer and there is one pool member per match. Process the matches in increasing positive magnitude, two at a time. Write the next two as $(p,K),(z,H)$, where
\[
 p<z,\qquad K<H,\qquad K>p,\qquad H>z.
\]
Use two pool members $u,v$, both smaller than $p$. From the last spine index descend by $K$ to $A$ and use
\[
 (P,Q)=(p,-H),\qquad A'=D+z,\qquad (P',Q')=(-u,-v).
\]
The increasing order is
\[
 D,D',B',C',A',A,B,C.
\]
Indeed $D'>D$ because $z>u,v$, and $A'<A$ because $H>z,p$. The terminals are $(B,A'-1)$ and $(B',D')$, with respective absolute differences $p,z,u,1$. The eight preceding and internal gaps receive
\[
 D-1,\ D'-1,\ D',\ B',\ A'-1,\ A',\ A,\ B.
\]
For the first pair, the rise from $A$ to $C$ and any distance from the previous spine endpoint to the previous minimum are together smaller than $K$. For each later pair the previous endpoint exceeds the previous minimum by $D'-D=z-u-v+1$ from the preceding pair. The next $K$ exceeds that preceding $z$ since it exceeds the next $p$. Separation therefore puts the whole new pair strictly below all earlier parts. This explains the increasing order of processing.

All steps are now used exactly once. Every terminal difference is dyadic, including $B'-(D'-1)=H$ in the odd initial part and $B-(D-1)=t$ in a single four. The internal indices lie near $Y$ and below $X-1$. The highest distinguished index is on the right of the highest long index, below both $X-1$ and the virtual endpoint obtained by the last step $X$. Thus the gaps work for both signs. The separated runs and short assignments of Lemma~\ref{lem:rank438} give common output $2N-1$.
\end{proof}

\begin{corollary}[An even surplus]\label{cor:even449}
Suppose $c>0$, $h=h_c>0$ and $0<d=q-h\le h$ is even. Let a surviving word start with a positive sign and let the $d$th largest positive free magnitude exceed the $d$th smallest negative magnitude. Then a common placement exists. In particular the canonical minimum is admitted for these parameters.
\end{corollary}
\begin{proof}
Reserve the largest $2d$ positive and smallest $d$ negative free magnitudes. These are available since $q\ge2d$ and $m-q\ge d$. The remaining $h-d$ positive magnitudes can be matched with the largest $h-d$ negative magnitudes. Indeed at the $(2d+i)$th positive sign the prefix bound gives at least $i$ earlier negatives. Deleting the smallest $d$ negatives leaves the required largest ones since $m\ge3h+2$.

Apply the construction in Theorem~\ref{thm:boundary449} with $a-d$ retained fours and the same remaining list, postponing the final step $X$. Its allocation uses exactly the remaining powers. When $a-d=1$ use the even initial part and the list alone. The largest free magnitude, reserved and positive, now takes the spine above every existing index. Append $d$ fours alternating ascending and descending, starting with an ascending four. Use the $d$ largest reserved positives as connectors in decreasing order, including the first rise. The other $d$ positives provide the internal steps of the ascending fours and the $d$ negatives those of the descending fours. Every connector dominates all new internal steps, so the appended blocks occur in spine order numerically.

Use the ascending and descending rows of Theorem~\ref{thm:extreme443}. The first ascending four has its preceding gap already filled by the highest mark of the old part. Each descending four receives $A-1$ from its ascending predecessor, and the last descending four fills the final gap. Finish with $X$. For the minimum, Lemma~\ref{lem:min449} gives $2d$ initial ones, so both size conditions hold.
\end{proof}

\paragraph{What can change in one exchange.}
At $n=9$, $c=2$ use the odd initial part above with $H>z>w>v>u$. Exchange $z$ and $w$ in magnitude order, keeping the numbered signs in the same spine positions. Now $H>w>z>v>u$, and the numerical order is
\[
 D',B',C',D,B,C,A,A'.
\]
The old terminal $A'-1$ and the neutral $A$ occupy the same gap. Thus even one allowed exchange can destroy a fixed terminal assignment. In this example keep the spine and change just the primed terminal pair to $(B',D')$. The distinguished indices become
\[
 D'-1,\ D',\ B',\ D-1,\ D,\ B,\ A-1,\ A,\ A'.
\]
This verifies the repair for both signs. The example does not refute preservation of existence.

The optional check \texttt{anc/binary449/verify.py} compares the minimal vectors with the prefix test through $17$ arms and tests the explicit assignments with no remaining list through $25$ arms and on larger samples. The proofs above are independent of those checks.
\subsection{All positive corrections}

\begin{theorem}\label{thm:positive450}
For every odd $n\ge5$ and every $c>0$ in $D(n)$, a key admits a common placement if and only if it survives Theorem~\ref{thm:prefix442}. Consequently both counts at this correction equal $2^m-F(n,c)$, and existence is preserved under $10\mapsto01$ in decreasing magnitude order.
\end{theorem}

\begin{proof}
Necessity is known. For sufficiency take $h=h_c>0$, using Theorem~\ref{thm:central444} otherwise. As in Theorem~\ref{thm:boundary449} retain $a=h+1$ fours of unit one and keep the remaining list fixed. Put $g=m-(3a-1)$. This is zero exactly for $\delta=0,c=b$. Otherwise the list uses $g-1$ free powers internally and one connector. Write $x_1>\cdots>x_q$ for the positive magnitudes and $V_1>\cdots>V_k$ for the negative magnitudes. Then
\[
 q=h+d,\qquad k=2a-d+g,\qquad t=2d.
\]
We first prove a stronger assertion for $0\le d\le h$. We allow $a$ to decrease independently of the fixed list, always taking $h=a-1$. Require prefix excess at most $t$ and, for odd $d$, forbid $t$ initial ones and also, when $g=0$, all ones before all zeros. We claim that one can start with $Y$, finish with $X$, send $-1$ to $Y-1$ and keep all interior long indices and their gap marks within a bounded multiple (depending on the length) of the largest free magnitude from $Y$. We fill both exterior gaps as in Theorem~\ref{thm:boundary449}. This implies the common placement by the same short traversal argument. Induct on $a$. For $d=0$ use that theorem's construction, including the single descending four followed by the list if $a=1$.

\paragraph{Attachments.}
Before the final $X$, use the largest free magnitude as connector to an omitted group. If negative, this places the group below the entire recursive construction, where it must fill preceding gaps. If positive it goes above and must fill following gaps. The bound around $Y$ makes this valid at sufficiently large separation. Reversing the group and reflecting long and odd indices by $j\mapsto-j$ and $z\mapsto-z-1$ preserves the signed step multiset and exchanges the gap conventions. Indeed the sources $A,D-1$ exchange roles. Use the notation of Theorem~\ref{thm:boundary449}. For preceding gaps a single four with steps $P,Q$ works with terminals $A-1,B$ if $P>0$ and either $Q>0$ or $Q<-P$.

For two fours denote their indices by $A,B,C,D$ and $E,F,G,J$. Give the five nonunit steps in spine order, including the join, and the terminals in source order $A,D-1,E,J-1$. All letter magnitudes in this display are positive.
\[
\begin{array}{c|c|c}
\text{steps}&\text{conditions}&\text{terminals}\\\hline
p,q',-H,-u,-v&H\text{ largest},\ u<v&B,E-1,F,E-v\\
-u,-v,p,r,q'&r\text{ largest},\ u<v,\ p<q'&A-1,B,D,F
\end{array}
\]
Both fill preceding gaps. In the first row the order is $J,F,G,E,A,B,C,D$, with $J<E-v<F$. In the second it is $D,B,C,A,F,G,J$ with $E$ inserted either between $D,B$ or between $A,F$. These orders verify the gaps directly. The differences in magnitude are respectively $(p,H,u,u)$ and $(1,v,p,q')$.

\paragraph{Deleting signs.}
For $d>0$ the following deletions remove one or two fours, including the outer connector. Write $j$ for their number and $l$ for the number of positives deleted. Then $h'=h-j$ and $d'=d-l+j$. We always delete the first $l$ positives, together with possibly the first negative and possibly the last two negatives. For clarity, if the first negative is deleted write $f=1$, otherwise $f=0$. At any retained positive before the deleted tail negatives the old excess drops by $l-f$ (the first negative when deleted precedes all retained positives). After reaching the deleted tail negatives only positives remain, so the final excess $2d'-h'-2-g$ bounds that part. This verifies the new prefix bound whenever $l-f\ge2(d-d')$.

If the first sign is positive, use the following cases in order.
\begin{enumerate}
\item If $d\ge2$ and $x_2>V_{k-1}$, remove the first four positives and last two negatives. Use $x_1$ as connector and the second two-four row. Here $d'=d-2$. For odd $d'$ a forbidden initial run would imply $2d$ initial positives originally, since the last two negatives cannot occur before a retained initial run with no retained negative. Likewise a pure order of the remainder would imply a pure original order.
\item If $d=1$, $q\ge3$ and $x_2>V_{k-1}$, remove the first three positives and $V_1,V_{k-1},V_k$. The first two-four row applies since $V_1>x_2$ by the initial-run restriction. Here $d'=0$.
\item Otherwise remove $x_1,x_2,V_1$. We have $V_1>x_2$ by the run restriction for $d=1$ or by $V_{k-1}>x_2$. Use the mixed single four with $d'=d-1$. If positives remain, at least $k-2$ negatives precede them and at most one follows the first of them. Thus the peak is at most the larger of zero and the final excess plus one, and neither forbidden order occurs.
\end{enumerate}

Suppose the first sign is negative. If the peak is below $t$ and we do not have even $d$ with prefix $01^t$, remove $V_1,x_1,x_2$ by the ascending single four. Here $d'=d-1$, and the strict peak bound supplies the missing unit in the excess estimate. Either parity failure would force the excepted prefix since $q\ge t$.

For even $d$ with prefix $01^t$ and $q=t$, we have $h=d$. Reserve the smallest $g$ negatives for the list. Of the $a+1$ other negatives use two in a descending first four with $Q=-V_1$. Insert the list immediately after $D$ if present, descending by its largest reserved magnitude and filling preceding gaps. Use the $a-1$ largest positives as connectors to the remaining fours, alternating ascending and descending starting with ascending. They use the remaining $a-1$ positives and $a-1$ negatives internally. They occur in increasing block order strictly between $D$ and $B$ of the first four, since $V_1$ dominates and every positive dominates every other negative. Use terminals $B,D$ on the first four and the rows of Theorem~\ref{thm:extreme443} thereafter. The first $D-1$ fills the gap before $D$, the terminal $D$ precedes the first ascending four, and the last descending four supplies the mark before $B$.

Defer even $d$ with prefix $01^{t+1}$. In every remaining case the peak is $t$ or we have even $d$ with prefix $01^t$ and $q>t$. Thus $h\ge d+1$ and $x_1>V_{k-1}$ (with only one later negative the peak could not reach $t$, and the displayed prefix itself leaves at least two negatives). Delete $V_1$, the first three positives and the last two negatives by the second two-four row. Here $d'=d-1\le h-2$. For odd $d'$ either forbidden order would imply the deferred prefix, since a retained initial run must precede all negatives other than $V_1$ and $q\ge t+1$.

\paragraph{The deferred prefix.}
Write $H=V_1$, $R=h-d-1$. Match the $R$ positives after the prefix with the next $R$ largest negatives as in Theorem~\ref{thm:boundary449}. Each matched negative dominates its positive by the prefix bound. Reserve the smallest $g$ remaining negatives for the list. The pool has $R+d+3$ members. Put aside single fours by exactly the procedure there until $s$ matches remain with all their positives above the remaining pool. If $s$ is odd take out the smallest such positive and its match for the initial construction.

Use $H$, the first five positives and five pool members for four fours. For odd $s$ include also the match just taken out and one more pool member for five fours. Their sign words in decreasing magnitude are respectively
\[
 01111100000,\qquad 01111101000000.
\]
Reserve $d-2$ further pool members and $x_6,\ldots,x_{2d+1}$ for an expansion. This leaves one pool member per unused match and an even number of such matches.

Here are the four finite assignments. Number the word positions from zero. The permutation gives the steps other than the fixed units. A signed code of absolute value $i$ adds or subtracts entry $i$ of the zero-based list $(1,Y,|P_0|,|P_1|,\ldots)$ where $P_j$ are the permuted steps. Thus $0$ adds one and $-0$ subtracts one. Use sources $-1,A_1,D_1-1,A_2,D_2-1,\ldots$ in order. Use rows one and two for $d=2$, rows three and four otherwise, choosing the longer row for odd $s$.
{\small
\[
\begin{array}{c|l}
\text{permutation}&\text{codes}\\\hline
7,6,4,0,9,2,10,8,3,1,5&1,-2,0,-5,0,-0,9,-10,-12\\
13,0,3,8,12,4,5,2,1,9,11,7,10,6&1,-2,4,-5,0,8,10,-11,0,-0,15\\
6,0,1,10,9,3,2,5,4,7,8&1,-2,4,-5,0,8,10,-11,0\\
11,10,7,6,12,1,5,4,2,13,9,3,0,8&1,-2,0,-5,0,8,10,-11,0,-14,0
\end{array}
\]}
In rows three and four temporarily add $M+U=x_6+x_7$ after $D_2$ before the next join. Put $G_*=D_2+M$. The rows have one mark per gap including both exterior gaps. The band
$[G_*-U/2,G_*+2U]$ in the last two rows has no long index or mark. Immediately below the final $D$ there is room of width at least $x_5/2$ free of other long indices and of the band.

For reproducibility, \texttt{anc/binary450/verify.py} checks these comparisons. Equivalently assign position $i$ magnitude $256^{20-i-3\mathbf1_{i\ge6}}$, use $Y=256^{21}$ and $M,U=256^{14},256^{13}$, and sort the long indices including zero. Counting indices at most each mark gives exactly $1,\ldots,4j+1$ for $j$ fours. The band endpoints are strictly separated from the rows by dominance. After doubling, the differences tested have coefficients and constant terms of absolute value below $64$, so the first nonzero coefficient decides each comparison for arbitrary sufficiently separated powers.

For $d\ge4$ insert $d-2$ fours after $D_2$. Use the largest $d-2$ expansion positives as successive connectors in decreasing order, starting with $M,U$. Use the others internally on ascending fours and the reserved negatives on descending fours. Alternating ascending and descending gives following gaps by Theorem~\ref{thm:extreme443}. The first block lies at $G_*$ up to an error smaller than $U/8$, the rest at $G_*+U$ within the same tolerance. The actual displacement differs from $M+U$ by less than $U/8$. Comparisons across the insertion retain a nonzero coefficient of $M$ since the codes never use $M$, and comparisons on one side are unchanged. The band stays empty of old indices and marks by the same dominance. In both rows the mark of the gap containing the band lies below the band, as checked by the same comparisons, so following gaps are required.

Finally insert the put-aside singles, the list and the paired matches from Theorem~\ref{thm:boundary449}, in that order, starting from the final $D$. They fit strictly in the gap below it since all their powers are smaller than $x_5$. They fill preceding gaps, leaving the old mark $D-1$ immediately before $D$. This completes the stronger induction.

\paragraph{Larger surplus.}
For $d>h$ use ordinary induction on $h$, taking $h\le3$ from Theorem~\ref{thm:three445}. Delete the first three positives and reduce $n,c$ by $4,1$ respectively. This removes one retained four, preserves the list and gives $h'=h-1,d'=d-2$. Now $q'=h+d-3\le2d-4$. The prefix test is automatic. A pure remainder implies a pure original word since the last positive was retained. The only possible new run failure therefore has $d=h+1$ odd, pure order and $g>0$. In all other cases apply induction and restore the positives by Lemma~\ref{lem:insert440}.

In the exceptional case $a=d$ is odd. Reserve $x_1$ and $g-1$ negatives for the list. There remain $2a-2$ positives and $a+1$ negatives. Alternate descending and ascending fours starting and ending with descending, using the largest $a-1$ remaining positives as connectors, exactly as in Theorem~\ref{thm:extreme443}. Append the list above by $x_1$ with following gaps and finish with $X$. This completes sufficiency. The counting and exchange statements follow from Corollary~\ref{cor:count442} and Lemma~\ref{lem:min449}.
\end{proof}

The script \texttt{anc/binary450/reduce.py} checks the sign deletions for $1\le h\le5$ and $0\le g\le2$ independently of the geometric assignments.

\subsection{Negative corrections with arbitrary sign order at large surplus}

For $c<0$ a one denotes an actual negative step. Read the free word in decreasing magnitude. Put $h=h_c>0$, $a=h+1$, $g=m-(3a-1)$ and $\lambda=\mathbf1_{g>0}$. As in Theorem~\ref{thm:three445}, keep $a$ fours of unit $-1$ and combine the remaining blocks into a list if $g>0$. The list uses $g-1$ internal free steps and can fill either preceding or following gaps.

\begin{theorem}\label{thm:tail451}
Delete the first $a-1+\lambda$ signs for purposes of counting only. If the remaining word contains at least $a$ ones, a common placement exists. For odd $a$ it suffices to have $a-1$ ones there. In particular every word with
\[
 q\ge 2a-1+\lambda-\mathbf1_{a\ {\rm odd}}
\]
works, without restrictions on interleaving or length.
\end{theorem}
\begin{proof}
Reserve the deleted powers as connectors. From the tail select $2a$ steps with as many ones as possible, assigning any others to the list. This is possible since the tail length is $2a$ for $g=0$ and $2a+g-1$ otherwise. Write $z$ for the number of selected zeros. Thus $z\le a$, with $z=a+1$ also allowed for odd $a$.

\paragraph{Groups.}
A single four with two ones fills either convention. Two fours together can use two ones and two zeros with a connector of either sign larger in magnitude than all four steps. Indeed reverse the spine order in the two rows of Theorem~\ref{thm:positive450}, keeping the physical assignments. This negates the steps and units and exchanges the roles of the two triples of each four. In the first row put the connector at $-H$ before reversal, and in the second put it at $r$. Thus both signs are covered. For following gaps first reverse and reflect as in that theorem. The same argument with two positive internal steps before reversal gives the single four.

Whenever $2b'$ selected steps have an even number $z'\le b'$ of zeros, use $z'/2$ double groups and $b'-z'$ single fours. Give the smallest $z'/2$ reserved connectors to the double groups. The others join the groups, including the list if present. Each external join dominates all internal offsets. The largest intervening join orders any two groups numerically, so the union fills either convention when all its groups use that convention.

If $z$ is even and $z\le a$, use this rule directly, starting at $Y$ and ending with step $X$. Fill preceding gaps and send $-1$ to $X/2-1$, as in Lemma~\ref{lem:rank438}.

\paragraph{An initial four using a leading power.}
If $z$ is odd, take a selected zero of magnitude $Z$ and a selected one giving the actual step $Q<0$. If $z=a+1$ with $a$ odd, take two selected zeros instead, giving $Z$ and $Q>0$. In either case the remaining $2(a-1)$ steps have an even number of zeros at most $a-1$. Use the group rule on these steps. Reserve the largest connector for the join from the initial four to this entire part, which includes the list if present. There are exactly enough connectors since each double group uses one internally and replaces two blocks by one.

Start the spine with
\[
 A=Z,\qquad B=Z+Y,\qquad C=B-1,\qquad D=C+Q.
\]
For the sources $-1,A-1,D$ use the terminals
\[
 2Z-1,\qquad C,\qquad
 \begin{cases}D+Y&Q<0,\\D-1&Q>0.\end{cases}
\]
The magnitudes of the differences are $2Z,Y$ and either $Y$ or one. For $Q<0$ the order is $A,D,C,B$ and the marks in gap order are $A-1,2Z-1,D,C,D+Y$. For $Q>0$ the order is $A,C,B,D$ and the marks are $A-1,2Z-1,C,D-1,D$.

A negative join places the entire remaining part above $2Z-1$ and below both $C,D$. Use following gaps. A positive join puts it above both $B,D$. For $Q<0$ it is below $D+Y$, so use preceding gaps. For $Q>0$ use following gaps since the old last mark is $D$. All comparisons follow because the join dominates the remaining offsets and $|Q|$, while $Y$ dominates all free steps. Finish with step $X$. Every mark lies below both $X-1$ and the virtual endpoint $N$. The separated runs and short traversal of Lemma~\ref{lem:rank438} now give common output $2N-1$. The numerical bound follows by charging at most one lost one per reserved connector.
\end{proof}

\begin{corollary}\label{cor:range451}
To prove the full characterization it suffices to treat surviving negative corrections with $h\ge7$ and
\[
 0\le d=q-h\le h+\lambda-\mathbf1_{h\ {\rm even}}
\]
whose tails fail Theorem~\ref{thm:tail451}.
\end{corollary}
\begin{proof}
Combine the results through Theorem~\ref{thm:six448} for $h\le6$ with Theorems~\ref{thm:positive450} and~\ref{thm:tail451}, using the count restriction $q\ge h$.
\end{proof}

\begin{proposition}\label{prop:ballot451}
At $d=1$ a negative correction admits a common placement whenever no prefix has more ones than zeros.
\end{proposition}
\begin{proof}
Work in reversed spine order on the interior alone, so ones give positive steps $p_1>\cdots>p_a$ in magnitude order. Write the zero magnitudes as $H_1>\cdots>H_{2a-1+g}$. The hypothesis gives $H_i>p_i$ for $1\le i\le a$. Reserve the smallest $g$ zero magnitudes for the list and its connector if present.

Take pairs of successive positives starting at odd indices $i$. Use the first two-four row of Theorem~\ref{thm:positive450} with steps
\[
 p_i,p_{i+1},-H_i,-u,-v,\qquad u<v.
\]
Choose the $u,v$ without repetition from the last $2\lfloor a/2\rfloor$ unreserved zero magnitudes. Each pair ends at its numerical minimum. If another group follows among the retained fours, descend by $H_{i+1}$ to start it. For odd $a$ finish with the mixed single four $p_a,-H_a$, also ending at its minimum. The indices used for the rows and joins before allocating $u,v$ are exactly $1,\ldots,a-1$ for even $a$ and $1,\ldots,a$ for odd $a$. Each new group lies below the old minimum since its initial rise is dominated by the joining magnitude. All fill preceding gaps. Append the list below the last minimum using its largest reserved magnitude as negative join, again filling preceding gaps.

Reverse this interior back to actual spine order and translate its first index to $Y$. The physical marks still fill preceding gaps, since reversal negates all units and exchanges the triples. Equivalently one may construct the list directly in actual order at the translated location with preceding gaps. Finish with $X$ and use $-1\mapsto X/2-1$ as before.
\end{proof}

The optional check \texttt{anc/binary451/verify.py} tests the explicit placements for the empty list and the single extra pair of step $-1$. The arguments for general lists use Theorem~\ref{thm:central444}.

\subsection{One unit of slack at the negative boundary}

\begin{theorem}\label{thm:slack452}
Let $c<0$, $h=h_c$ and $q=h$. Every free word whose prefix excess of ones over zeros is at most one admits a common placement. Here ones denote negative steps in decreasing magnitude order. At this boundary the number of surviving words outside this assertion is exactly
\[
 \binom{m}{h-2}-\binom{m}{h-3},
\]
with negative lower indices giving zero. These are precisely the words of maximum prefix excess two.
\end{theorem}
\begin{proof}
The count follows by reflection at levels two and three, since the final excess is nonpositive and $d=0$ gives no parity exclusion. We may take $h\ge7$ by the results through Theorem~\ref{thm:six448}.

Write $R=h-2$ and $g=m-(3h+2)$. Retain $h+1$ negative fours and the usual remaining list. Write $v>u>p_1>\cdots>p_R$ for the magnitudes of the ones. Among the $2h+2+g$ zeros reserve the smallest $g$ for the list including its connector, the next six in increasing order as $a,b,c',d',e,f$, and the largest as $H$. The remaining $2R-1$ magnitudes in decreasing order are $K_1,\ldots,K_{2R-1}$. Put $M=K_1$. At the $j$th one there are at least $j-1$ earlier zeros. Hence
\[
 H>u,\qquad K_i>p_i\quad(1\le i\le R).
\]

\paragraph{A group with controlled ends.}
Use the construction of Proposition~\ref{prop:ballot451} on the $R$ ones of magnitudes $p_i$ and the zeros of magnitudes $K_i$, including the reserved list. In the auxiliary positive orientation each pair ends at its minimum, as does any final single four. The maximum exceeds the first index by at most $p_1+p_2+1$, since each subsequent group lies below the previous minimum. The list, if present, can extend below its own final index by less than $a/16$ by separation. In particular the terminal displacement in that orientation is $-U$ with $U=M$ plus terms of strictly smaller magnitude, since $K_1$ occurs with negative sign and dominates all other terms.

In actual order start this group at $G$ and end at $G+U$. Put
\[
 B_*=a/8,\qquad W=\min(M,u)/8.
\]
For preceding gaps reverse the auxiliary spine, keeping the marks. For following gaps reflect the auxiliary spine and its marks without reversing. The following intervals contain the long indices, omissions and marks of the group, in the stated order.
\[
 [G-B_*,G+U+W],\qquad [G-W,G+U+B_*].
\]
Indeed $p_1$ is below both $M$ and $u$ by separation. In the auxiliary paired rows the terminals lie between the extreme indices of the pair or within one unit of them, and the same holds for the mixed single. The list and its connector have total offsets smaller than $a/16$. These estimates allow the unit shifts in reflection and the omissions.

\paragraph{The three other fours.}
In the table write $c,d$ locally for $c',d'$. A row gives eleven signed steps. Start at zero and process four objects, each entered by one step. Object $j+1$ is the group just constructed, entered at $G$. Each other object is a four using the next two steps with unit $-1$ between them. Take the last step to $N$. The displacement column gives the signed terminal offsets for $-1$ and then for $A-1,D$ of each of the three fours in spine order. The cut is $N$ for sign zero and the displayed power minus one for sign one.
{\small
\[
\begin{array}{c|c|c|l|l}
 & j&\text{cut}&\text{steps}&\text{displacements}\\\hline
1&3&N&b,d,e,Y,-v,-u,H,f,a,X,c&2b,d,-1,-v,H,f,-1\\
2&3&f-1&a,b,c,H,d,e,Y,-u,-v,X,f&2a,b,-1,1,-e,-Y,v\\
3&3&f-1&c,b,d,f,Y,-v,-u,a,e,H,X&2c,1,-d,Y,-u,a,-1\\
4&1&N&b,f,e,Y,H,a,d,-u,-v,X,c&2b,f,-1,1,-d,u,-X\\
5&1&e-1&c,a,d,e,H,b,f,X,-v,-u,Y&2c,1,-d,1,-f,-X,u
\end{array}
\]}
When $H>v$ use row one for sign zero and row two or three for sign one according as $u<f$ or $u>f$. When $v>H$ use rows four and five. Only row one uses following gaps.

\paragraph{Verification of the assignments.}
Temporarily replace $U$ by $M$, leaving the group interior blank. In increasing order insert $u<v$ into $a,b,c,d,e,f,M,H,Y,X$ subject to $u<H$ and $v<Y$. This gives $36$ orders with $v<H$ and eight with $v>H$. For each sign the comparisons are checked in \texttt{anc/binary452/verify.py}. For clarity the complete tests are as follows.
\begin{enumerate}
\item The twelve long indices besides zero and the six omissions $A-1,D+1$ are distinct and strictly between zero and $N$. The additional cut for sign one is interior and avoids them.
\item Sort zero, the twelve indices and the cut. The six neutrals and seven terminals give exactly one mark in each successive half-open gap.
\item The indicated closed interval for the group is inside $(0,N)$ and misses every old cut, omission and mark. In row one its gap has a mark below the interval. In the other rows the mark is above the interval whenever the interval lies below the last cut.
\end{enumerate}
For these tests encode the twelve ordered powers by successive powers of $256$ starting with $256$. After multiplication by eight the differences have coefficients and constant term of absolute value below $128$ by the displayed rows (each path uses a power at most once, has at most three units and a terminal offset of at most twice one power). Thus the comparisons hold for all sufficiently separated scales. Replacing the temporary displacement by $U$ preserves them as well. In comparisons not involving $W$, the coefficient of $M$ is exactly the coefficient of the temporary displacement. If it cancels the change cancels too. Otherwise the change is of smaller order than $M$. When $W=M/8$ occurs, a nonzero integer displacement coefficient cannot be canceled by the eighth. When $W=u/8$ the same integer coefficient argument applies unchanged.

The third test allows insertion of the group, with the old mark left before it in row one and after it in the other rows. Beyond the last cut preceding gaps alone are required. The separated runs and short assignments as in Theorem~\ref{thm:three445} give common output $2N-1$. This proves the assertion.
\end{proof}

The matching above uses one zero for $H$ before matching the $K_i$. At a prefix of excess two this allocation can fail.

\subsection{The full negative boundary}

\begin{theorem}\label{thm:boundary453}
Let $c<0$ and $q=h=h_c$. A common placement exists exactly when every prefix in decreasing magnitude order has at most two more ones than zeros. Consequently the contribution at this $q$ to the admitted key count at $c$ for either sequence is
\[
 \binom{m}{h}-\binom{m}{h-3}.
\]
\end{theorem}
\begin{proof}
Use Theorem~\ref{thm:prefix442} for necessity and reflection at three for the count. By Theorem~\ref{thm:slack452} and the results through Theorem~\ref{thm:six448}, assume $h\ge7$ and that the maximum prefix excess is two. The key change is to reserve the $R$th zero instead of the first, where $R=h-2$. We construct a group whose two ends have different bounds on the distance to the corresponding numerical extremes.

\paragraph{Allocation.}
As before let $g=m-(3h+2)$, keep $h+1$ negative fours and reserve the smallest $g$ zeros for the remaining list including its connector. The ones have magnitudes
$v>u>p_1>\cdots>p_R$. Write the other zeros in decreasing order as
\[
 K_1,\ldots,K_{R-1},H,t_1,\ldots,t_R,f,e,d,c,b,a,
\]
where $c,d$ are local names for powers. Put $M=K_1$. The prefix bound gives
\[
 K_i>p_i\ (i<R),\qquad H>p_R,\qquad u>f.
\]
The first two inequalities follow by counting zeros before the $(i+2)$nd one. For the last, either $u>H>f$ or $H>u$. In the latter case at least $R$ zeros precede the second one, and excess two could then occur only at the last one with exactly $R$ earlier zeros. In that event $p_1<H$ and $u>p_R>t_1>f$.

\paragraph{The auxiliary group.}
We first give the construction with $R$ fours of unit $+1$, positive steps $p_i$ and negative magnitudes $K_i,t_i$, filling preceding gaps. Start at zero and denote the last index by $-U$. Its long indices, omissions and marks lie strictly between
\[
 -U-\min(M,u)/8\qquad\text{and}\qquad H/8.
\]
If $p_1<H$ and $p_R<t_1$, apply Proposition~\ref{prop:ballot451} in its auxiliary orientation without a list. Its hypotheses hold since the $R$th available negative magnitude is $t_1$. The initial rise is at most $p_1+p_2+1$ and the end is the minimum.

Otherwise begin with $s=R$. While $s>2$ and $p_s$ is smaller than the largest remaining pool member among the $t_i$, take that member $t$ and use a single four with steps $p_s,-t$ and terminals $A-1,B$. Decrease $s$ by one. The join convention throughout is that after processing index $i$, if the next index to process is $i-1$, use the joining step $-K_{i-1}$. There is no join before the first four. Each single ends at its minimum.

There are now $s$ pool members left. If $s>2$, all are smaller than $p_s$. If $s=2$, we only need both to be smaller than $p_1$. This holds since at least one single was used, so $p_R<t_1$ and the first case would have applied if $p_1<H$.

\paragraph{Three fours when $s$ is odd.}
Write $\alpha=p_{s-2}$, $\beta=p_{s-1}$, $\gamma=p_s$, $P=K_{s-2}$ and $Q=K_{s-1}$. Take three pool members $x>y>z$. We have $P>\alpha$, $Q>\beta$ and $\gamma>x$. Use the following steps other than units, with terminal displacements in source order $A,D-1$ for successive fours.
\[
\begin{array}{c|l|l}
 &\text{steps}&\text{displacements}\\\hline
\alpha>Q&\gamma,-P,\alpha,-x,-Q,\beta,-y,-z&
\gamma,\alpha,-x,\beta,-y,1\\
\alpha<Q&\gamma,-P,\alpha,-x,-y,\beta,-Q,-z&
\gamma,\alpha,-x,1,-Q,1
\end{array}
\]
These rows fill preceding gaps. Relative to the first index the upper extreme is below $2\gamma$, and relative to the last index the lower extreme is above $-2\alpha$, including omissions and marks. For a direct check substitute successive powers of $256$ in the orders
$z,y,x,\gamma,\beta,Q,\alpha,P$ and
$z,y,x,\gamma,\beta,\alpha,Q,P$. The numbers of long indices at most the successive sorted marks are $0,\ldots,11$ in each row. Dominance justifies the substitutions as below. Decrease $s$ by three.

\paragraph{The remaining pairs.}
While $s>0$ take two pool members $x,y$ and use the paired construction of Theorem~\ref{thm:boundary449} with steps
\[
 p_s,-K_{s-1},p_{s-1},-x,-y
\]
and terminals $(B,A'-1),(B',D')$. The order there only needs $x,y<p_{s-1}$ and $K_{s-1}>p_{s-1}>p_s$. In particular $D'>D$ even when $p_s$ is smaller than a pool member. The rise above the first index is at most $p_s+1$ and the distance of the last index above the minimum is less than $p_{s-1}+1$. Decrease $s$ by two.

Each join to a part starting at index number $i$ in the descending processing of subscripts has magnitude $K_i>p_i$. This dominates both its rise and the previous distance above the minimum, which is at most $2p_{i+1}+2$. Thus each part is strictly below the preceding one with room for the exterior marks. Every $K_i$ is used once, either internally or as a join. The first rise is at most $2p_R+2$, and the final distance above the minimum is at most $2p_1+2$. Since $H>p_R$ and $\min(M,u)>p_1$, this proves the stated bounds. In all cases $U$ has leading term $M$.

\paragraph{The outer assignments.}
Use the convention of Theorem~\ref{thm:slack452} for the three other fours, with the group entered after $j$ fours. Put $W=\min(M,u)/8$ and $B_*=H/8$. Reversing the auxiliary spine with its physical marks gives preceding gaps in
$[G-W,G+U+B_*]$, while reflecting it gives following gaps in
$[G-B_*,G+U+W]$. The strict bounds proved above have room for the odd-index shift under reflection. Use following gaps only in the second row. The last column gives the displacements from $-1$ and then from $A-1,D$ of each exterior four in order.
{\small
\[
\begin{array}{c|c|c|l|l}
\text{condition}&j&\text{cut}&\text{steps}&\text{displacements}\\\hline
M<v&1&N&a,d,f,Y,H,-v,-u,X,b,e,c&2a,d,-1,-v,X,b,-1\\
M>v&1&N&c,e,b,H,X,a,d,-u,-v,Y,f&2c,e,-1,1,-d,u,-Y\\
\text{all}&3&d-1&a,b,c,e,f,d,Y,-v,-u,X,H&2a,b,-1,1,-d,-Y,u
\end{array}
\]}
If the list is present, place it first, entering it from zero by its largest reserved zero magnitude $J$. Fill preceding gaps. Its final index $L$ equals $J$ plus smaller terms. All its indices and marks are strictly between zero and $2J$. Start the displayed steps at $L$, or at zero when the list is absent. The initial neutral remains $-1$.

\paragraph{Finite comparisons.}
The file \texttt{anc/binary453/verify.py} checks the two three-four rows and the following $24$ outer cases. Above $a,b,c,d,e,f$ interleave $H<M$ and $u<v$ in all six ways, then append $Y,X$. Assign these twelve powers successive values $256^2,\ldots,256^{13}$, using $U=M$ and $L=0$ or $256$. For each cut perform the three tests of Theorem~\ref{thm:slack452} with the present intervals, before inserting the list and group. The interval is interior, misses all old cuts, omissions and marks, and has the required gap orientation. In particular in the following case its old mark is below it. In a preceding case it either has its old mark above it or lies above the last cut. The lower end of the interval, every nonzero cut, every omission and every mark are above $512$.

After clearing eighths all coefficients and constants in these tests are below $128$ in absolute value by the same path-length bounds as in Theorem~\ref{thm:slack452}. The comparison with $512$ uses twice the auxiliary power $256$ even when the list is absent. For the three-four tests there are only three units and each compared expression uses a partial sum and at most one terminal displacement or twice a power. Thus all comparisons persist by dominance. Replacing $M$ as displacement by $U$ is valid by the eighth-coefficient argument there. For a nonempty list replace the auxiliary power by $J$ and the initial offset by $L$. In ordinary comparisons the coefficient of $J$ is precisely that of the offset, so either the change cancels or it is of smaller order. In the lower-bound comparisons the coefficient after subtracting $2J$ is nonzero since the offset occurs at most once. Hence the list fits before the first old mark and cut, filling preceding gaps and leaving the old first mark after the list. Inserting the group as in Theorem~\ref{thm:slack452} completes both placements with common output $2N-1$.
\end{proof}

The optional program \texttt{anc/binary453/expand.py} also checks actual expanded placements.
\subsection{The unrestricted first surplus for negative corrections}

\begin{theorem}\label{thm:one454}
Let $c<0$, $h=h_c$ and $q=h+1$. In decreasing magnitude order write a one for a negative free step. A common placement exists if and only if every prefix has excess at most four and the word does not begin with four ones. For $m\ge4$ the admitted key count at these parameters, for either sequence, is
\[
 \binom{m}{q}-\binom{m}{q-5}
 -\binom{m-4}{q-4}+\binom{m-4}{q-5}.
\]
\end{theorem}
\begin{proof}
Necessity follows from Theorem~\ref{thm:prefix442}. Reflect at the first hit of five to count words violating the height bound. Among the remaining words beginning with four ones, the suffix must stay at or below its starting height. Reflection at one in this suffix gives the second subtraction with its correction. These reflections apply since the final excess is at most four ($m\ge3h+2$). Take binomial coefficients with negative lower index to be zero.

For sufficiency we can assume $h\ge7$ by the results through Theorem~\ref{thm:six448}. Use $h+1$ negative fours and the remaining list of Theorem~\ref{thm:three445}. Set $R=h-2$ and $g=m-(3h+2)$. Reserve the smallest $g$ zeros for the list including its connector when present. Denote the magnitudes of the ones and of the unreserved zeros respectively by
\[
 w>v>u>p_1>\cdots>p_R,\qquad
 K_1>\cdots>K_{2R-1}>f>e>d>c>b>a,
\]
using $c,d$ locally as powers. Write $M=K_1$. The first-run condition and the prefix bound at the $(i+3)$rd one give
\[
 M>p_1,\qquad K_{i-1}>p_i\quad(2\le i\le R).
\]
This is one rank weaker from the second index onward than the matching in Proposition~\ref{prop:ballot451}.

\paragraph{The interior construction.}
Use the auxiliary positive orientation, with steps $+p_i,-K_i$, meaning all $R$ positive and all $2R-1$ negative steps. We build $R$ fours of unit one filling preceding gaps. Start at zero. The endpoint will be the minimum $-U$, with $U$ led by $M$. Put $W=\min(M,u)/8$. The long indices, omissions and marks will all belong to $[-U-1,W)$.

Keep $K_R,\ldots,K_{2R-1}$ in a pool. Partition the subscripts $1,\ldots,R$ into consecutive parts by the following rule. Each part starts at an index $i$ satisfying $K_i>p_i$, initially $i=1$. If $i<R$, take $i,i+1$ together and then include the longest consecutive run starting at $i+2$ on which $p_j>K_j$, allowing an empty run. The first unused index thus satisfies the required starting inequality. If $i=R$, take a final singleton. Join each new part to the previous endpoint by $-K_{i-1}$, omitting this join at $i=1$.

For a singleton use internal steps $p_R,-K_R$ and terminals $A-1,B$. The pool member $K_R$ is still available because we always take the smallest members first. This mixed four ends at its minimum and fills preceding gaps.

For a longer part let $A_0$ be its starting index and use the first two-four row of Theorem~\ref{thm:positive450} with steps
\[
 p_i,p_{i+1},-K_i,-x,-y,
\]
where $x<y$ are the two smallest available pool members. This works since $K_i>p_i>p_{i+1}$ and $K_i>x,y$. In the notation of that row the second four starts at $E=A_0+p_i+p_{i+1}+1-K_i$ and ends at the minimum $D_*=E-x-y+1$. In particular the gap $[E,A_0)$ contains just the mark $E$.

\paragraph{Inserting a run in reverse order.}
Process the included run from its largest subscript down to $i+2$. For each $j$ take the next smallest unused pool member $t$. From the current minimum $D_*$ rise to $A=D_*+p_j$ and use
\[
 B=A-K_{j-1},\qquad C=B+1,\qquad D=C-t,
 \qquad\text{terminals } B,D
\]
for sources $A,D-1$. Replace $D_*$ by $D$ after this operation.

To see why the reversal works, the new $A$ is strictly between $E$ and $A_0$. In $A-E$ the positive $p_j$ dominates the initial pool steps and every earlier change in the run. Indeed all those drops have magnitude at most $K_j<p_j$, and the earlier rises are smaller than $p_j$. Thus $A$ exceeds every previously inserted $A$ in that gap as well. On the other hand $K_i$ dominates the entire rise from $E$, proving $A<A_0$. The neutral $A$ therefore splits the last subgap before $A_0$, leaving its former mark to the left. Since $K_{j-1}>p_j$, the other three indices satisfy
\[
 D<B<C<D_*.
\]
The new marks $D-1,D,B$ fill the first three gaps, while $D_*-1$ still precedes the old minimum. This proves the gap assertion and preserves the minimum endpoint. The terminal differences have magnitudes $K_{j-1}$ and one.

Within each part the largest rise from its start is bounded by $2p_i+2$, including the marks and omissions. Each joining step dominates this rise by $K_{i-1}>p_i$. Thus successive parts lie below the preceding minimum with room for the preceding marks. For a part $i,\ldots,l$ of length at least two the negative steps outside the pool used internally are exactly $K_i,\ldots,K_{l-1}$ in magnitude. Together with the joins these exhaust $K_1,\ldots,K_{R-1}$. One pool member per four is used in total. The first rise is below $W$ by separation, and the lower bound follows from the minimum endpoint and the assignments. This proves all the claims about the interior.

\paragraph{Six outer assignments.}
Reverse the auxiliary spine to obtain preceding gaps in $[G-2,G+U+W]$, or reflect as in Theorem~\ref{thm:boundary453} to obtain following gaps in $[G-W,G+U+2]$. Here $G$ is the actual entry and $G+U$ the exit. The margins allow the unit shifts of the odd indices. Use the initial list convention of that theorem, with largest reserved zero $J$ when present. Enter the group after $j$ exterior fours. As before the eleven steps specify the entries into four objects, two internal nonunit steps per exterior four and the final step. Terminal displacements start with the source $-1$, then use $A-1,D$ for each exterior four. Rows one to three use following gaps and rows four to six preceding gaps.
{\small
\[
\begin{array}{c|c|c|l|l|r}
 & j&\text{cut}&\text{steps}&\text{displacements}&\text{orders}\\\hline
1&1&N&b,e,c,f,Y,a,-w,d,-u,-v,X&2b,e,-1,1,w,w,v&190\\
2&1&N&a,d,-v,e,f,-w,-u,X,Y,b,c&2d,d,-1,X,u,Y,-1&55\\
3&3&N&d,e,f,X,c,a,-u,-v,-w,Y,b&2d,e,-1,1,-a,u,w&40\\
4&1&f-1&a,b,c,f,Y,-u,-v,-w,d,e,X&2a,b,-1,-u,-w,d,-1&194\\
5&2&X-1&b,f,a,X,c,-u,d,e,-w,-v,Y&2b,f,-1,c,-1,-w,-1&83\\
6&3&v-1&b,X,c,-u,d,a,Y,-v,-w,e,f&2b,X,-1,1,-a,-Y,w&8
\end{array}
\]}
The final column counts orders using the first successful row for the requested sign. The choice of cut for sign one is allowed by the dyadic cut rule used in Theorem~\ref{thm:three445}.

\paragraph{Exhaustion and transfer.}
The finite check in \texttt{anc/binary454/verify.py} uses every interleaving of $u<v<w$ with $a<b<c<d<e<f<M$, optionally prepending $J$ to this latter chain before interleaving. Append $Y<X$ above both chains. There are $\binom{10}{3}+\binom{11}{3}=285$ orders per sign. Encode the ordered magnitudes by successive powers of $256$ starting at $256$. Use $U=M$ temporarily and start the outer steps at $J$ if present, zero otherwise. For each row test the following conditions.
\begin{enumerate}
\item The exterior long indices besides zero and their omissions are distinct and strictly inside $(0,N)$. Any sign-one cut is also interior and avoids them.
\item Sorting zero, the twelve exterior long indices and the cut gives one exterior mark in each successive half-open gap.
\item The stated closed group interval is interior and misses the exterior cuts, marks and omissions. For following gaps it lies in a gap whose mark is below it. For preceding gaps it either lies above the last cut or has its gap mark above it.
\item When $J$ is present the lower group bound, all nonzero cuts, all marks and all omissions exceed $2J$.
\end{enumerate}
These tests give the displayed counts. After clearing eighths the coefficients and constants have absolute value below $128$, since each partial sum uses each step at most once with at most three units and a terminal offset uses at most twice a power. Hence dominance transfers the comparisons to arbitrary sufficiently separated powers. In particular $M$ occurs only as the temporary displacement and possibly in $W$. As in Theorem~\ref{thm:boundary453}, replacing the displacement by $U$ cannot change a comparison, since a nonzero integer coefficient cannot cancel with an eighth. If present, $J$ occurs only as the initial offset and in the comparison with $2J$. Replacing the offset by the actual list endpoint preserves comparisons for the same reason, since its coefficient has magnitude at most one. Both replacements involve only smaller terms than their respective leading powers. The list fills preceding gaps below $2J$, and inserting the group preserves all required gaps by the third test. The short traversal therefore gives common output $2N-1$, even when the two signs use different rows.
\end{proof}

The additional check \texttt{anc/binary454/expand.py} replays expanded examples independently of the interval bounds for the outer rows. Combining the result with Corollary~\ref{cor:range451} and Theorem~\ref{thm:boundary453}, the remaining unrestricted negative cases have $h\ge7$ and $2\le d\le h+\lambda-\mathbf1_{h\ {\rm even}}$ and fail the sufficient tail condition of Theorem~\ref{thm:tail451}.

\subsection{Arbitrary negative surplus and the exact odd-chain constants}

\begin{theorem}[Unrestricted negative surplus]\label{thm:negative455}
Let $c<0$, $h=h_c$, $q=h+d$ and $d\ge2$. A common placement exists exactly when the prefix excess never exceeds $2d+2$ and, for odd $d$, the first $2d+2$ letters are not all ones (a shorter word automatically passes the latter test).
\end{theorem}
\begin{proof}
Necessity is Theorem~\ref{thm:prefix442}. By the results through Theorem~\ref{thm:six448} and Corollary~\ref{cor:range451}, take $h\ge7$ and suppose the tail test of Theorem~\ref{thm:tail451} fails. Put
\[
 k=h-d,\qquad g=m-3h-2,\qquad \lambda=\mathbf1_{g>0},\qquad
 i_0=\mathbf1_{h\ {\rm even}}.
\]
There are at least $d+i_0$ ones among the first $h+\lambda$ letters. Thus $k\ge i_0-\lambda$. Keep the $h+1$ fours of unit $-1$ and use the initial list of Theorem~\ref{thm:boundary453}, reserving the smallest $g$ zeros, including the entry $J$ if present. In decreasing order write $p_1,\ldots,p_{2d+k}$ for the magnitudes of the ones. Write $z_1<\cdots<z_{d+2k+2}$ for the unreserved zeros. At most $k+\lambda-i_0$ zeros precede $p_d$, so
\[
 p_d>z_{d+k+2-\lambda+i_0}.
 \tag{*}
\]
We reduce to at most four exterior fours. We describe the two kinds of insertions before giving the allocations and the finite certificate.

\paragraph{A packet between two jumps.}
An asterisk denotes jumps $-L,-S$ in either order, with $-S$ replaced by $+S$ when $S=Y$, the smaller leading power. The packet between them consists of $l$ fours. Its additional displacement and its entire extent relative to the point after the first jump, including marks and omissions, are strictly smaller in absolute value than $\min(L,S)/8$. We always give it smaller powers than either boundary power.

For insertion on an entry step take $l-1$ negative joins dominating all internal powers. Use $l$ internal steps of each sign. For even $l$ form pairs as in Theorem~\ref{thm:tail451}, giving the smallest joins to the pairs and the others to the spaces between pairs. For odd $l$ we require one internal positive larger than one internal negative in magnitude. Use these for a single four by reversing the mixed single of Theorem~\ref{thm:positive450}, pairing the rest. All groups fill the same requested convention. Separation proves the extent bound.

\paragraph{Splitting a four.}
We can also replace an internal step of a four $A,B,C,D$ with $B=A+P$, $C=B-1$, $D=C+Q$. Here $l$ is even and both jumps are negative. Use $l$ dominating negative joins, $l-1$ other negative steps and $l$ positive steps. For replacement of $P$ start at $A=A_1$ and jump to $B_1$, then take the unit and a negative step. Join from $D_j$ to $A_{j+1}$ for $1\le j\le l$. Give even fours two positive steps and odd fours from the third two negative steps. Jump from $A_{l+1}$ to the old $B$ (translated by the additional displacement), then continue with $C,D$. The exterior sources $A-1,D$ keep their prescribed offsets.

Inside the packet use terminals $C_j$ for $D_j$ ($1\le j\le l$), and for $A_{j+1}-1$ use $A_{j+1}$ if $j$ is odd and $D_j-1$ if $j$ is even. The latter difference is the join magnitude. These fill preceding gaps. Indeed the groups in increasing numerical order are $A_{l+1}$, then fours $l$ down to $2$, then $D_1,C_1,B_1$. The first mark is $A_{l+1}-1$. For each even four the order is $A,C,B,D$ with marks $A-1,A,C,D-1$ preceding these four indices. For each odd full four the order is $D,C,B,A$ with preceding marks $D_{j+1},D,C,A-1$. The last three indices have preceding marks $D_2,D_1,C_1$. Dominance of the joins gives all intergroup inequalities. For replacement of $Q$ reverse and reflect this construction, reversing the boundary order and sending odd indices $x$ to $-x-1$ under reflection. This fills following gaps. In both cases the two old exterior omissions stay with their respective ends. The new omissions are local to the packet, and the same extent bound applies.

\paragraph{Allocation conventions.}
For two negative jumps take $L=p_1,S=p_2$, and for a positive jump take $L=p_1,S=Y$. After the jumps take the next largest available ones for joins. Unless specified otherwise use the largest remaining ones for the negative internal steps. Thus with two negative jumps either insertion uses $2l+1$ ones, and with a positive jump the entry insertion uses $2l$. Denote the remaining exterior ones in increasing magnitude by $u,v,w$ as needed. Exterior zeros are named $a,b,c,\ldots$ in increasing order, using letters locally. The following cases specify the row families of the certificate.

\paragraph{Even $d$ with $k\le0$.}
Here $k=-1$ or $0$, and $k+\lambda-i_0=0$. Use $l=d-2$, the smallest $l$ zeros and two negative jumps. Even a split uses at most the first $d$ ones for boundaries and joins. This leaves $b_0=k+3$ exterior fours and $b_0$ exterior ones, with all exterior zeros below $S$. Use family T.

\paragraph{Odd $d$ and a mixed case for even $d$.}
Take all odd $d$ (then $k\ge0$), and also even $d$ with $k\ge1$ if
\[
 p_{d+2}<z_d\quad\text{or}\quad(k\ge4\text{ and }p_{d+1}<z_{d+5}).
\]
Use $l=d-1$. For odd $d$ take the first $l$ zeros in increasing order. For even $d$ take $z_1,\ldots,z_{l-1}$ and $z_d$ if the first inequality holds, otherwise $z_{d+5}$. Include $p_{d+2}$ among the internal ones in this even case, exchanging it for another internal one if necessary. This supplies the mixed single. All selected zeros are below $p_d$ by (*).

For $k=0,1$ use family T with two negative jumps, $b_0=k+2$ exterior fours and $b_0-1$ exterior ones. Here $d\ge6$, so $p_{d+2}$ is within the first $2d-1$ ones. At most $k+1$ zeros exceed $S$. Use entry insertion except that a split is allowed when all exterior ones exceed all exterior zeros and $S$ exceeds them too. In that event the mixed case is impossible since the largest exterior zero exceeds $z_d$ and the exterior ones follow $p_{d+2}$. The extra join $p_{d+1}$ then dominates all selected zeros.

For $k\ge2$ set $R=k-1$. Keep the largest $2R-1$ zeros $K_1>\cdots>K_{2R-1}$ for a core, leaving six exterior zeros after the packet allocation. Indeed the selected zeros are among the smallest $d+5$. Put $M=K_1$ and $r_j=p_{2d+1+j}$ for $1\le j\le R$. We have
\[
 M>r_1,\qquad K_{j-1}>r_j\quad(2\le j\le R).
\]
The first inequality follows from the forbidden initial run for odd $d$ and from the selected mixed zero for even $d$. For the second, at least $j-1$ zeros precede this one by the prefix bound. The core therefore uses exactly the reverse-order construction of Theorem~\ref{thm:one454} in auxiliary orientation with steps $+r_j,-K_i$. For $R=1$ use its singleton.

If $M<S$, use family A with two negative jumps and entry insertion. The jumps and joins take $p_1,\ldots,p_d$. After allocating the internal ones from the first $2d+1$ there remain two exterior ones $u<v$ from that segment. The core has the bounds of Theorem~\ref{thm:one454} since $u>r_1$.

If $M>S$, use family D. Keep $w=p_1$ outside and use $p_2,\ldots,p_d$ as positive auxiliary joins. Prepend the $l$ extra fours in auxiliary orientation to the core, using the same internal allocation with signs reversed. Two other exterior ones $u<v$ remain from the first $2d+1$. Give the largest join $p_2$ to the final rise to the old start $A_0$. The preceding $l$ fours form pairs and possibly a mixed single as above, now in auxiliary orientation. All lie strictly below $A_0$ at distance led by $p_2$.

For $R\ge2$ they lie in the last subgap before $A_0$ of the interval starting at $E$ in Theorem~\ref{thm:one454}. Indeed $A_0-E$ is led by $M$, and the inserted rises there stay within $2r_1+2$ of $E$. The old mark is at $E$ or at the last inserted rise. Fill following gaps in the prepended group. For $R=1$ use preceding gaps instead, since the old gap from the minimum to $A_0$ has mark $A_0-1$. The endpoint is still the minimum. From the new start the upper extent is below $\min(M,w)/8$ since both powers exceed $p_2$. The total drop is led by $M$. Thus the enlarged core satisfies the same bounds with $w$ replacing $u$.

\paragraph{Remaining even $d$, $k\ge1$.}
Use $l=d$ and the smallest $d$ zeros. We have $p_{d+2}>z_d$, so even a split has enough dominating joins. Use a positive boundary jump for cut mode zero and two negative jumps for mode one.

For $1\le k\le3$ use families Z and P respectively, with $b_0=k+1$ exterior fours, $2b_0$ exterior zeros and $b_0-1$ or $b_0-2$ exterior ones respectively. At most $b_0$ zeros exceed the smaller boundary magnitude. For $k=3$ the last one is below the largest zero by the prefix bound.

For $k\ge4$ put $R=k-2$, $r_j=p_{2d+2+j}$ for $1\le j\le R$. Name the remaining zeros in decreasing order
\[
 K_1,\ldots,K_{R-1},H,t_1,\ldots,t_R,f,e,d,c,b,a.
\]
Put $M=K_1$. At least $j$ zeros precede $r_j$, giving $K_j>r_j$ for $j<R$ and $H>r_R$. Use the auxiliary group of Theorem~\ref{thm:boundary453}. Its interior proof uses just these inequalities and $u>r_1$, with $u=p_{2d+2}$. Here the pair case of Theorem~\ref{thm:boundary453} also occurs with $R=2$ initially. If its first construction does not apply, either $r_1>H$ or $r_2>t_1$. Since $H>t_1>t_2$ and $r_1>r_2$, both pool members are below $r_1$ in either case. In mode zero use family Y, keeping $v=p_{d+1}$ outside also. The first $d$ ones give the negative jump and the joins. In mode one use family B. We have $v>e$ in mode zero and $S>e$ in mode one since $p_{d+1}>z_{d+5}$.

\paragraph{Finite certificate for the exterior.}
The files in \texttt{anc/binary455} give a reproducible finite part of the proof. Here are the full order specifications. Interleave the chains in each row in increasing order, optionally putting $J$ at the bottom of the zero chain before interleaving. Append $Y<X$ above everything, writing $S$ for $Y$ in Z and Y. For T, P and Z write $b'=b_0$, $j$ for the number of exterior ones and $i$ for the mode. Use the first $j$ of $u,v,w$. In T and P append $S<L$ to this chain before interleaving, in Z append $L$ only. Require the smaller boundary magnitude to exceed $J$ if present. The limit counts exterior zeros above that magnitude.
\[
\begin{array}{c|c|c|c|c}
 &b'&j&\text{exterior zeros}&\text{limit}\\\hline
 T&2,3&b'&3b'-2-j&0\\
 T&2,3&b'-1&3b'-2-j&b'-1\\
 Z,P&2,3,4&b'-1-i&2b'&b'
\end{array}
\]
For $b'=4$ require $u$ below the largest exterior zero. The other rows use three exterior fours and the following chains, with juxtaposition meaning increasing order.
\[
\begin{array}{c|c|c|l}
 &\text{zero chain}&\text{other chain}&\text{restrictions}\\\hline
 A&abcdefM&uvSL&M<S\\
 D&abcdefM&uvw&v<M,\ a<w\\
 Y&abcdefHM&uvL&e<v\\
 B&abcdefHM&uSL&e<S
\end{array}
\]
Here $a<w$ follows from (*) and the allocation. Use both modes for T,A,D. The numbers of cases in T,A,D,Z,P,Y,B order are respectively
$652,162,526,1304,950,150,150$.

The file \texttt{rows} contains 98 witnesses reused across these 3894 cases. Each line gives family, mode, step string, boundary reversal bit, core following bit, packet following bit, cut code and terminal offsets. Read an entry then two internal steps per exterior four, except that an entry followed by \verb|#| enters the core instead. Finish with one step to $N$. Letters $u,v,w$ give negative steps. An asterisk uses the jumps in the stated order or in reverse for bit one. Code zero means $N$, otherwise cut at the indicated magnitude minus one. Offsets start at source $-1$, then use $A-1,D$ for each exterior four. Repeating a letter doubles its magnitude.

For clarity, the test in \texttt{verify.py} with \texttt{keys.py} and \texttt{core.py} substitutes successive powers of $128$ starting at $128$. Start at $J$ or zero, replace the core displacement by $M$ and omit the packet interior displacement. Protect the closed packet interval of radius $\min(L,S)/8$ about the position after the first jump. At core entry $G$ protect
\[
 [G-B,G+M+W]\quad\text{or}\quad [G-W,G+M+B]
\]
for preceding or following gaps respectively. In A,D use $B=2$ and $W=\min(M,u)/8$ or $\min(M,w)/8$ respectively. In Y,B use $B=\min(M,u)/8$ and $W=H/8$. These are the bounds after reversal or reflection in the cited constructions.

Check distinct interior long indices and omissions $A-1,D+1$, and a distinct interior cut in mode one. With zero and the cut included, each successive half-open gap must contain one mark, counting the exterior sources other than $-1$ and all assigned terminals. Protected intervals must be disjoint, interior and avoid these cuts, indices, omissions and marks. A following interval needs its gap mark below it, a preceding interval needs it above or may lie above the last cut. All nonzero cuts, indices, omissions, marks and protected intervals must exceed $2J$ when present. These tests permit simultaneous insertion, since two intervals in the same gap necessarily have compatible requirements on its unique mark.

\paragraph{Transfer.}
Use comparisons of marks with cuts to determine gap membership, so no comparison needs two terminal offsets. After clearing eighths all coefficients and constants have absolute value below $128$ (at most four exterior units, unit shifts, margins of two and offsets of at most twice one power). Thus the comparisons hold for sufficiently separated powers. As in Theorem~\ref{thm:one454}, the list and core displacements can be restored since their leading coefficients cannot cancel when the displacement matters. In particular $M$ is never a terminal or cut code and its possible fractional coefficient is an eighth.

For the packet, comparisons across both jumps retain at least one boundary power. Indeed a terminal uses at most one, and the verifier forbids using the other as cut in that situation. Comparisons with an endpoint of the protected packet interval retain the fractional coefficient at the smaller boundary power. Hence whenever the omitted displacement matters some term at least as large in rank as the smaller boundary survives. All omitted terms are strictly lower in rank than the corresponding surviving terms, so simultaneous restoration preserves the tests. The list fits below $2J$ as before. The gap and omission rules now give the short traversal for both modes with common output $2N-1$, completing the proof.
\end{proof}

\begin{corollary}[Exact constants for all consecutive odd chains]\label{cor:exact455}
For every odd $n\ge5$,
\[
 \boxed{\displaystyle C_n=C_{n,-}=\frac{2^m|D(n)|-F_n}{s_n!}} .
\]
Here $m=s_n-2$ and $F_n$ is the explicit binomial sum of Corollary~\ref{cor:count442}. The common values for $n=1,3$ are $1,5/2$ respectively.
\end{corollary}
\begin{proof}
Theorem~\ref{thm:prefix442} excludes the counted keys for either sequence. Theorems~\ref{thm:central444} and~\ref{thm:positive450} cover the central and positive cases. For negative corrections use Theorems~\ref{thm:boundary453}, \ref{thm:one454} and \ref{thm:negative455}. Thus every survivor has a common placement. Apply Corollaries~\ref{cor:keys436} and~\ref{cor:values429}.
\end{proof}

\subsection{Exact leading coefficients for three long arms at arbitrary positions}

\begin{theorem}\label{thm:gaps457}
For $X^aYX^bYX^cYX^d$ in prepending order, fix arbitrary nonnegative $a,b,c$ and put
\[
 s=a+c+2+\mathbf1_{\{b>0\}},\qquad
 \kappa=\begin{cases}
 2& b>0,\\
 4& b=0,\ c>0,\\
 5& b=c=0.
 \end{cases}
\]
The two leading constants of Theorem~\ref{thm:constant429} are
\[
 \boxed{\displaystyle C(a,b,c)=C_-(a,b,c)=\frac{\kappa\,2^{s-2}}{s!}.}
\]
In particular the actual positive size of $b$ has no effect on this coefficient.
\end{theorem}
\begin{proof}
Use $N=a+b+c+d+4$ and $L=\log_2 T$. We show that up to $O_{a,b,c}(L^{s-1})$ lengths both counts are given by the same signed sums
\[
 N=X+Y+\sum_{i=1}^{s-2}\epsilon_i x_i+\delta,\qquad
 X>Y>x_1>\cdots>x_{s-2},\qquad \epsilon_i=\pm1,
\]
where the magnitudes are powers of two. The correction set is $\{-1,1\}$ for $b>0$, $\{-2,-1,1,2\}$ for $b=0,c>0$, and $\{-2,-1,0,1,2\}$ for $b=c=0$.

\paragraph{Necessity at leading order.}
Let $u,v,w$ be the three long indices in spine order from the root, as in Theorem~\ref{thm:count426}. For the negative sign one is zero. If $w=0$, the last $a+1$ steps alone determine $N$, giving lower order. If $u=0$, go from zero to $v$ by $c+1$ steps, use the displacement $w-v$, then take $a+1$ steps to $N$. For $b=0$ the displacement is $\pm1$ or $\pm2$. For $b>0$ it is a signed power plus $\pm1$ or has absolute value two, the latter giving lower order.

If $v=0$ and $b>0$, use instead the reversed $c+1$ steps from zero to $u$, then the displacement $w-u$ and the final $a+1$ steps. The same separation restriction applies to this displacement. If $v=0$ and $b=0$, use just the step from zero to $w$ and the final $a+1$ steps. These give lower order unless $c=0$, in which case they give correction zero.

All magnitudes are at most $N+1$. Discard tuples having a bounded exponent or a bounded difference between two exponents, with any fixed sufficiently large bounds depending only on the gaps. These account for $O(L^{s-1})$ values by counting exponent choices. In the remaining path from zero to $N$, even a substituted displacement has both endpoints in $[0,N]$. The largest power must be positive since $N>0$. If the second largest were negative and occurred earlier, its partial sum would be negative. If it occurred later, the suffix beginning there would be negative. Both are impossible, even with the bounded correction included in its displacement. This proves the asserted upper description.

\paragraph{Placing the two outer segments.}
For the collision estimates here and in Theorem~\ref{thm:fivegaps458}, let $M$ be the largest gap whose power is split, taking $M=1$ if there is none. It suffices to take the smallest power and each ratio of successive decreasing powers at least $R=2^{M+6}$. Indeed, in a consecutive subpath the pieces of any one power have the same sign. If $D_*$ is the largest original power represented, its contribution has magnitude at least $D_*/2^{M-1}$, whereas all smaller powers together contribute at most $D_*/(R-1)$. Since $D_*\ge R$, the difference exceeds the sum of the bounded local shifts, including omission offsets. Comparisons involving only local shifts are checked within the corresponding groups. This fixed spacing leaves the leading count unchanged. Take $u=0$ for nonzero correction. Start with $Y$, use $c$ signed free powers to reach $v$, and reserve $a$ signed free powers followed by $X$ for the segment from $w$ to $N$. If $b>0$ reserve one more signed free power $\sigma D$ for the middle segment. Thus all prescribed indices other than zero and $N$ lie within $Y/4$ of $Y$ for sufficiently large separation. Distinct partial sums involving distinct large powers are separated by dominance, except within the explicitly described local groups.

For $b=0$ use $w=v+\delta$ and the nonzero-correction column assignments of Theorem~\ref{thm:triple425} with lower index $\min(v,w)$. They concern only the arms, so the extra short branches before and after this pair cause no change. The omitted index is adjacent to the pair and no other specified index meets it.

\paragraph{The middle segment when $b>0$.}
Put $w=v+\sigma D+\delta$ and $o=w-\delta$. Take first the step $\delta$ from $v$, then $b$ steps of sign $\sigma$ obtained by splitting $D$ into $b$ dyadic summands by repeated halving. These steps reach $w$ and miss the omission $o$. Indeed the unsigned partial sums of the split power are distinct multiples of at least $D/2^{b-1}$, while $o-v=\sigma D$. Every nonempty consecutive sublist using some split steps has their total magnitude at least $D/2^{b-1}$ and at most $D$. Hence it cannot cancel any nonempty sum of the other large powers, by separation. This also proves distinctness from both outer segments.

In the relative coordinates of Lemma~\ref{lem:rank438} use the triple $(w,o,v)$, since $|w-o|=1$ and $|o-v|=D$. More explicitly, the branch at $2w$ uses the odd neutral $2\min(w,o)+1$ and the branch at $2v$ uses the even neutral $2o$.
Write $m=\min(w,o)$ and give the odd neutral of index $m$ terminal index $2w-1-m$, at index distance one. Thus the two marks are $w-1,w$. Give the zero branch neutral $-1$ and assign this neutral terminal index $1$ if $v<w$, or $X/2-1$ if $w<v$. These choices have dyadic index differences from $-1$. In the first case the three marks in order are $1,w-1,w$ and in the second they are $w-1,w,X/2-1$. They fill the three successive gaps cut by $0,\min(v,w),\max(v,w)$ and the extra cut $N$ or $X-1$, respectively for signs zero and one. Here $X-1<N$ since the term $Y$ dominates all smaller corrections. Apply the adjacent assignments of Theorem~\ref{thm:thirteen434} to the remaining positions, including the even neutral.

\paragraph{Zero correction and completion.}
If $\delta=0$, necessarily $b=c=0$ in the proposed description. Use the zero-correction rows of Theorem~\ref{thm:triple425} with its parameter $a$ replaced by $Y$. They use only the fact that $Y$ is dyadic and there is room on both sides. In sign zero the three successive long indices are $1,0,Y$ with omission $Y+1$, and in sign one they are $1,Y+1,Y$ with omission $Y-1$. After $Y$ take the $a$ remaining signed powers and finish with $X$. These additional indices are distinct and avoid all the exceptional columns by separation.

In every construction the prescribed segment from the first long branch to the virtual endpoint leaves exactly $d$ short branches unused. Delete the omission and all prescribed indices except that first branch from $[0,N-1]$. The number of deletions is fixed. By Lemma~\ref{lem:holes429} traverse the remainder from $N-1$ to that branch, possible since both survive and are distinct for large separated powers. This gives the required prefix with common output $2N-1$.

\paragraph{Counting.}
For the lower bound choose all $s$ powers at most $T/(2s)$. For the upper bound they are at most $T+a+b+c+5$. Both ranges give $L^s/s!+O(L^{s-1})$ separated subsets. Distinct corrections are distinguished modulo eight. After subtraction the signed digits are nonadjacent and unique by the argument of Corollary~\ref{cor:values429}. Each subset therefore contributes $\kappa 2^{s-2}$ distinct lengths in the lower construction, and at most that many in the upper description. This proves the result.
\end{proof}

\subsection{Five long arms with arbitrary fixed gaps}

\begin{theorem}\label{thm:fivegaps458}
For $X^{g_0}YX^{g_1}YX^{g_2}YX^{g_3}YX^{g_4}YX^d$ let all five gaps be fixed nonnegative integers. Write
\[
 A_0=g_0+1,\quad B_0=g_2+1,\quad C_0=g_4+1,\quad
 z=\mathbf1_{g_1=0}+\mathbf1_{g_3=0}.
\]
If $(g_1,g_2,g_3)\ne(0,0,0)$, put $s=A_0+B_0+C_0+2-z$. Then
\[
 \boxed{\displaystyle C=C_-=\frac{2^{s-2}}{s!}
 \begin{cases}3&z=0,\\7&z=1,\\9&z=2.\end{cases}}
\]
If $g_1=g_2=g_3=0$, put $s=A_0+C_0+2$. Then
\[
 \boxed{\displaystyle C=C_-=\frac{2^{s-1}-E}{s!},\qquad
 E=\begin{cases}
 2&g_4>0,\\
 1&g_4=g_0=0,\\
 0&g_4=0,\ g_0>0.
 \end{cases}}
\]
\end{theorem}

\begin{proof}
Put $N=d+7+\sum g_i$ and $L=\log_2 T$. Number the long branches $1,\ldots,5$ in prepending order. The direction from the root to the virtual endpoint visits them in reverse order. Use the separated-power counting argument of Theorem~\ref{thm:gaps457}. In particular a description with fewer than $s$ powers and bounded correction costs $O(L^{s-1})$ lengths. With exactly $s$ powers we may assume their smallest magnitude and consecutive ratios exceed any sufficiently large fixed bound depending on the gaps. For paths between zero and $N$ with all intervening vertices in $[0,N]$, the two largest powers $X>Y$ must occur positively. This applies also to paths obtained by reversals and shortcuts, since the vertices retained are actual indices. A signed power with a bounded correction is treated as one displacement here.

\paragraph{Upper bound outside the four-consecutive case.}
In the negative order pair the four nonzero long indices as in Lemma~\ref{lem:odd427}, using the nearer extremes in a double omission as in the proof of Theorem~\ref{thm:seven431}. Indeed the two extreme even neutrals then have their parents immediately outside the gap. Match each to the nearer omitted odd position. Thus each pairing displacement is a signed power plus $\pm1$, or has absolute value two. If dyadic it has magnitude one or two.

Use the auxiliary path of Theorem~\ref{thm:odd427} from $N$ to zero. It starts with the segment of weight $A_0$ to branch 1. The two other spine segments join $2,3$ and $4,5$, of weights $B_0,C_0$. Each pairing edge has weight one. Mark $1,2$ if $g_1=0$ and $3,4$ if $g_3=0$. Each mark gives a direct dyadic step. The total weight is $s+z$. A discarded cycle costs at least two, so if any cycle occurs we either have lower order or, for $z=2$ and cost two, retain at most one pairing edge. In that equality case the surviving correction is $\pm1$ (a bounded pairing edge would save another power).

Without a cycle the path after branch 1 has edge types pairing, spine, pairing, spine. For $z=0$ both pairings must contribute powers, giving corrections $-2,0,2$. For $z=1$ shortcut the marked endpoints. If joined by one edge it is a pairing, now of magnitude one or two, leaving one other pairing. If the span has weight two and two edges, replace it by the marked step, leaving one pairing. A greater weight saves at least two powers. Thus the possible leading corrections lie in $[-3,3]$.

For $z=2$ we have $B_0\ge2$. If the path first visits the $4,5$ segment after branch 1, reaching branch 2 costs at least three after branch 1 and uses both pairing edges. Shortcut to 2, leaving correction zero at leading order. Otherwise the next two vertices are $2,3$ in some order. If 3 comes first, shortcut from 1 to 2 across weight $1+B_0$, leaving at most one pairing and saving at least two powers. If 2 comes first, its pairing with 1 is bounded. The mark from 3 to 4 now either bounds the other pairing or shortcuts across weight $1+C_0$. In every case the leading correction belongs to $[-4,4]$.

\paragraph{Realizing every correction in these sets.}
Use branch 5 at zero, then $C_0$ steps to 4, a pair segment to 3, $B_0$ steps to 2, a pair segment to 1, and $A_0$ steps to $N$. Begin with $Y$ and finish with $X$. Each pair segment with zero gap uses one step from $\{\pm1,\pm2\}$. Each positive gap $b$ uses a signed free power plus a freely chosen $\pm1$. The sums of the two corrections give precisely the three sets above, independently of the free signs. Give the largest free magnitude to the $B_0$ segment. Assign the remaining free powers bijectively to the other large steps, including one for each positive gap.

For a positive gap realize its displacement by splitting its power into $b$ same-sign dyadic steps as in Theorem~\ref{thm:gaps457}. Write the pair in numerical order as $l<r$, with $r-l=D+e$, $e=\pm1$. In the direction from $l$ to $r$ take the split steps of total $D$ first and the unit $e$ last, reversing the path if necessary. Omit $o=l+e$. The split steps miss $o$ by separation. Use the triple $(l,o,r)$, so the odd neutral index is $\min(l,o)$ and the even neutral is at relative position $2o$. Give the odd neutral the other index in $\{l-1,l\}$ as terminal. For separation one use $o=l-1$ and for separation two use $o=l+1$, with the same triple and rule. All required differences are dyadic.

The two pairs are disjoint in numerical order since the intervening segment contains the largest free magnitude. All prescribed indices lie strictly inside $(0,N)$ except the endpoints. To check collisions between different segments, collect a partial split of either power as a coefficient of that power. Every nonzero such coefficient has magnitude at least $2^{1-b}$, so the largest power present dominates the bounded units. Within a pair the only close approach is the explicit unit or bounded step, and the omission is unused. Each pair supplies the two marks $l-1,l$ in its preceding gaps. Send the neutral of index $-1$ at zero to $X/2-1$ in index notation, filling the last gap. As in Lemma~\ref{lem:rank438} use cut $N$ or $X-1$ and the adjacent assignments. This gives both signs.

\paragraph{Four consecutive long branches.}
Now $g_1=g_2=g_3=0$. If zero occurs at branch 4, the remaining path uses only $3+A_0$ steps. In the only possible tie $C_0=1$, two of the three subsequent long branches must be paired, impossible since separated steps give their difference divisible by eight. Zero any later gives lower order. Thus zero is at 5. Write the next four indices as $A,B,C,D$. At least one of the three internal steps is at most four in magnitude by the same divisibility argument. At leading order exactly one is small. The argument of Theorem~\ref{thm:five430} locating the small step and the two omissions is internal to these four indices. It gives
\[
 B=A+P,\qquad C=B+e,\qquad D=C+Q,\qquad e=\pm1,
 \qquad o_1=A+e,\quad o_2=D-e.
\]
Indeed both pairs cross the small step and neither can span two separated large powers, forcing the middle step and the crossing pairs. Consecutive omissions would require separation three, absent here. The two odd neutral indices are $a=A+(e-1)/2$, $b=D-(e+1)/2$. The initial and final segments have $C_0,A_0$ large steps respectively. For $A_0=C_0=1$ the result is exactly Theorem~\ref{thm:five430}. Otherwise $m=s-2\ge3$ free signs remain after the two leading positives.

\paragraph{Two exceptional words.}
Suppose $C_0>1$, $e=1$, and the decreasing free word is either all negative or positive only at its first position. If $P,Q$ are both positive, there are too few positive steps left to start and end positively. If they have opposite signs the positive dominates the negative, so $D>A$ and $B,C$ lie on the same side of $[A,D]$. Then $A,D-1$ occupy the same gap, impossible by Theorem~\ref{thm:five430}.

Thus both are negative. The order is $D,B,C,A$ and the exterior gaps already contain $D-1,A$. In the negative relative coordinates the two omitted even positions are occupied by neutrals and all other even positions by branches. In particular the neutral at $-1$ cannot use either neighbor as a terminal, since $-2$ is outside the interval and zero is occupied. Its terminal is therefore odd, say $2t+1$, and the dyadic distance $2(t+1)$ forces $t=2^j-1$ for some $j\ge0$. Thus its terminal must have index $2^j-1$ in $[D,A)$. Indeed the negative-order gap argument applies to these terminal indices as well, since every intervening even short branch or even neutral requires an adjacent odd terminal. But all positive steps dominate all negative ones. If the initial segment has only one positive $Z$, then $Z/2<D<A<Z$ with $A$ below $Z-1$ since the segment has another step. If it has more than one positive, let $Z$ be the largest. Then $Z<D<A<2Z$ with $A$ below $2Z-1$. Neither interval permits this terminal.

\paragraph{Assignments for the other words.}
Use $X$ last. Unless otherwise specified start with $Y$ and distribute unused free steps arbitrarily into the two outer segments. In relative coordinates use the triples $(A,A+e,C),(D,D-e,B)$. Write $T_*=X/2-1$. The table gives terminals in index notation for $-1,a,b$. Signs in the second column refer to $P,Q$.
\[
\begin{array}{c|c|l|ccc}
 e& &\text{condition}&t_0&t_a&t_b\\\hline
 +1&++&&0&B&D\\
 +1&-+&|P|>Q&0&B&D\\
 +1&--&A=Y&Y-1&B&D\\
 -1&--&&0&B-1&D+2Y\\
 -1&++&P=Y,\ A<Y-1&Y-1&B-1&D-1\\
 -1&+-&P=Y,\ |Q|<Y&T_*&B-1&D-1
\end{array}
\]
For $e=1$ use the first row if two free positives exist. With just one positive and a larger free negative use the second. In all other surviving cases $C_0=1$ and two negative steps are available, giving the third row. For $e=-1$ use the fourth row if two free negatives exist. Otherwise start with a free positive, use only positive steps on the initial segment, set $P=Y$ and take the unique negative as $Q$ if present, otherwise another positive. There are enough positives since $m=C_0+A_0$.

All steps to and from the four stay interior by dominance, with the first positive dominating the remaining initial steps and $X$ dominating everything else. The table differences are dyadic by substitution. For clarity, the orders of the four long indices and of the five marks in the six rows are
\[
\begin{array}{c|ccccc}
 ABCD&t_0&a&t_a&b&t_b\\
 BCDA&t_0&t_a&b&t_b&a\\
 DBCA&b&t_b&t_a&t_0&a\\
 DCBA&t_0&b&t_a&a&t_b\\
 ACBD&a&t_0&t_a&t_b&b\\
 ADCB&a&t_b&b&t_a&t_0
\end{array}
\]
Each mark lies in the corresponding gap with outer cuts zero and $N$ or $X-1$. This verifies the adjacent assignments in both signs.

Finally in all constructions the fixed segment from the first long branch to $N$ has distinct indices and avoids the omissions. Delete its branch indices other than zero and the two omissions. Lemma~\ref{lem:holes429} joins $N-1$ to zero through the remaining indices, supplying exactly $d$ preceding short branches and common output $2N-1$. Counting the separated subsets and using uniqueness modulo a fixed power of two greater than eight as in Theorem~\ref{thm:gaps457} now gives the two formulas.
\end{proof}

\subsection{Seven long arms with arbitrary fixed gaps}

\begin{theorem}\label{thm:seven460}
Consider $X^aYX^fYX^bYX^hYX^cYX^jYX^uYX^d$, with the seven gaps
$(a,f,b,h,c,j,u)$ fixed and nonnegative. Put
\[
 z=[f=0]+[h=0]+[j=0],\quad
 I=[f+b+h=0\text{ or } h+c+j=0].
\]
Put $s=7+a+b+c+u-z+I,\quad m=s-2$. Brackets denote indicators. For both counts the leading constant is
\[
 \boxed{\displaystyle C=C_-=\frac{K\,2^m-E}{s!}.}
\]
If $I=0$, then $E=0$ and $K=4,9,11,13$ for $z=0,1,2,3$, respectively.
If $I=1$, then $K=3$ for $z=2$ and $K=7$ for $z=3$. In this case use the following rules in order.
\begin{enumerate}
\item If $h+c+j=0$, then
\[
 E=\begin{cases}
 0&u=0,\\
 2&u>0,\ b>0,\\
 2[f<5+u]&u>0,\ b=0 .
 \end{cases}
\]
\item Otherwise $f+b+h=0$ and
\[
 E=\begin{cases}
 2&u>0\text{ or }j=0,\\
 [a=0,\ c>0]&u=0,\ j>0 .
 \end{cases}
\]
\end{enumerate}
\end{theorem}

\begin{proof}
Use $N=d+10+a+f+b+h+c+j+u$ and $L=\log_2 T$. Number the long branches $1,\ldots,7$ in prepending order. We count descriptions
\[
 N=X+Y+\sum_{i=1}^m w_i x_i+\delta,\qquad
 X>Y>x_1>\cdots>x_m,\quad w_i=\pm1 .
\]
The powers are sufficiently separated for the fixed gaps. As in Theorem~\ref{thm:gaps457}, descriptions with fewer powers, a bounded exponent or a bounded exponent difference contribute $O(L^{s-1})$ lengths. We can increase all fixed separation requirements below simultaneously. The two largest signs are positive on any path from zero to $N$ staying in $[0,N]$, including paths which traverse an actual spine segment backwards. The correction is bounded. We first bound its possibilities using only the negative sign.

\paragraph{Finite reduction of the upper bound.}
Use the pairing of Theorem~\ref{thm:seven431}. Add a virtual vertex numbered 0 at $N$; distinguish this number from the scaled index zero at a long branch $q$. Draw the four edges $01,23,45,67$ of costs $1+a,1+b,1+c,1+u$. Here an edge written $ij$ joins vertices $i,j$. Draw a mark edge of cost one on each of $12,34,56$ whose gap is zero. These edges have correction set $\{0\}$. For each perfect matching of the six vertices other than $0,q$ add the three matching edges. On a marked pair the matching edge costs zero with corrections $\{\pm1,\pm2\}$ since the distance is dyadic. Other matching edges cost one with corrections $\{\pm1\}$, except that a bounded distance of two can instead save that power. Edges can be traversed either way.

Each simple path from 0 to $q$ gives a description with at most its cost in powers. Discard a graph if some path costs less than $s$. Along paths of cost $s$ every power must be present at leading order. Intersect the sums of correction sets over all such paths, since the correction is unique modulo sixteen. The following finite computation gives the unions over surviving graphs:
\[
\begin{array}{c|c|c}
 I&z&\text{corrections}\\\hline
 0&0&-3,-1,1,3\\
 0&1,2,3&[-3-z,3+z]\cap\mathbb Z\\
 1&2&-2,0,2\\
 1&3&[-3,3]\cap\mathbb Z
\end{array}
\]
For $I=1$ and correction $+2$ the full list of possibilities is as follows. Include both applicable lines in case of overlap.
\[
\begin{array}{c|c|c|c}
 \text{condition}&q&\text{matching}&\text{additional possibility}\\\hline
 h+c+j=0&7&12,35,46&q=2:\ 17,35,46\quad(f>0)\\
 f+b+h=0&7&13,24,56&q=6:\ 13,24,57\quad(j>0)
\end{array}
\]
For reproducibility, \texttt{anc/binary460/upper.py} loops over the $2^7$ binary gap vectors, seven choices of $q$ and fifteen matchings, giving $13440$ graphs. Start at vertex 0 with cost zero and set $\{0\}$. For every incident edge to an unvisited vertex add its cost and take the sumset with its correction set. Stop at $q$ or above cost $s$. Every graph reaches $q$ within budget. This suffices for arbitrary gaps: on increasing a positive even-subscript gap by one, $s$ increases by one but any simple path cost increases by at most one. Thus an old strict saving persists and every old tight path remains tight or gives a strict saving. Increasing a positive odd-subscript gap changes no graph data.

\paragraph{Placement conventions.}
We use relative positions, triples and marks as in Theorem~\ref{thm:fivegaps458}. The outer cuts are zero and either $N$ or $X-1$. Write $T_*=X/2-1$. Normally start with $Y$ and finish with $X$. The $m$ free steps are assigned without repetition. Any steps not specified individually fill their designated segments in arbitrary order. The large steps not expressly split occur only once, so separation excludes coincidences between nonlocal indices. The split-power estimate of Theorem~\ref{thm:gaps457} applies also with three pairs.

A pair segment of gap $n$ uses a displacement $V+y$. If $n=0$, $V=0$ and $y=\pm1,\pm2$; otherwise $V$ is a signed free step and $y=\pm1$. For endpoints $l<r$ in numerical order we can supply marks $l-1,l$ (preceding) or $r-1,r$ (following). Use the pair construction of Theorem~\ref{thm:fivegaps458} for the former and reverse and reflect for the latter. Explicitly, for $r-l=|V|+\eta$ with $V\ne0$ omit $l+\eta$ or $r-\eta$, respectively. From $l$ to $r$ put the unit $\eta$ last or first, respectively, splitting $|V|$ into $n$ powers. Reverse the steps for the other direction. For separation one omit $l-1$ or $r+1$; for separation two omit the middle index. The odd neutral always has the smaller index of the omission and its adjacent parent. A pair inserted in a gap whose old mark is below the pair fills following gaps, and otherwise preceding gaps.

For $I=0$ put branch 7 at zero. Use the three pair segments of gaps $j,h,f$ in that order. Between them put $c+1,b+1$ steps, reserving the two largest free magnitudes, one in each intervening segment. Before and after use $u+1,a+1$ steps including $Y,X$. The three pair intervals are disjoint by dominance. Give each preceding marks and send the neutral of index $-1$ to $T_*$. The sums of the three local corrections fill exactly the first two lines of the correction table.

\paragraph{A four and a pair.}
For $I=1$ use a four $A,B,C,D$ with $B=A+P$, $C=B+e$, $D=C+Q$, $e=\pm1$, and a pair as above. If $h+c+j=0$ put the four first, with pair gap $n=f$ and bridge length $b+1$. Otherwise put the pair first, with $n=j$ and bridge length $c+1$. The bridge joins the two groups. Start at branch 7 of index zero and use $u+1$ steps before the groups and $a+1$ steps after. Write $\delta=e+y$. For $\delta=\pm1$ take $e=-\delta$; for $|\delta|\ge2$ take $e$ of the sign of $\delta$; for zero take $e=-1$. These choices use precisely the permitted pair corrections.

Use the two triples of Theorem~\ref{thm:fivegaps458}. In the following display the terminal indices are from $-1,A+(e-1)/2,D-(e+1)/2$. These are the corresponding rows of that theorem:
\[
\begin{array}{c|l|ccc}
 e&\text{steps}&t_0&t_A&t_D\\\hline
 1&P,Q>0&0&B&D\\
 1&P<0<Q,\ |P|>Q&0&B&D\\
 -1&P,Q<0&0&B-1&D+2Y\\
 -1&P=Y,\ Q>0&Y-1&B-1&D-1\\
 -1&P=Y,\ Q<0&T_*&B-1&D-1
\end{array}
\]
For $e=1$ take two free positives if possible, otherwise the unique positive and a larger negative when available. For $e=-1$ take two free negatives if possible. Otherwise begin with a free positive, use $P=Y$, and give $Q$ the only negative if present, another positive otherwise. All steps outside the four in these last two rows other than local units are positive, so $0<A<Y-1$. In every row reserve the largest remaining interior magnitude for the bridge, making it larger than $|V|$ when present. Consequently the pair lies wholly in one gap of the four and misses its marks. Indeed comparisons to the four retain the bridge magnitude or a larger term; the additional marks $0,T_*,D+2Y$ are outside the pair, and in the fourth row $Y-1$ separates the initial small indices from those after $P$. Insert the pair in the indicated convention.

\paragraph{Two special free words.}
Only $e=1$ with all free signs negative or only the largest free sign positive remains. Call these words $W_0,W_1$, respectively. For $|y|=2$ put $P=w_1x_1$, $Q=-x_2$, and use the smaller negative steps elsewhere. The pair has endpoints $l,l+2$ and neutral index $l$. Use the following terminal indices, the last from $l$:
\[
\begin{array}{c|c|cccc}
 & &t_0&t_A&t_D&t_l\\\hline
 W_0&\text{four first}&0&A-1&B&l-Q\\
 W_1&\text{four first}&T_*&A-1&B&l-Q\\
 W_0&\text{pair first}&T_*&B&D&l+P\\
 W_1&\text{pair first}&T_*&B&D&l-P
\end{array}
\]
For the four first, $l+2<D$ and $D<l-Q<B$ since the bridge is negative and smaller in magnitude than $|Q|$. For $W_0$ the pair is below $D<B<C<A$, and for $W_1$ it is between $A$ and $D$. For the pair first, $l>A$ and $0<l-A<|Q|/4$. For $W_0$, $C<l+P<A$; for $W_1$, $0<l-P<A<l+2<D$. These orders give one mark per gap.

It remains to decide $+2$, so $e=y=1$. We give necessity before the final constructions.

\paragraph{The forced path for $+2$.}
Use the matching table, reading the path from the zero branch to the virtual endpoint. In each line the four consists of the four consecutive vertices supporting the two crossing matches. Its three actual steps have the form $P,e,Q$ above. To see this, shortcut across either crossing match, using the other outside step of the four. These two tight paths have the same outside segments. Each uses one pair correction from the separate pair and one from the crossing match, necessarily $+1$ each. The separate pair is a unit step if marked, otherwise a signed power plus one. If $R+1$ is the first crossing displacement, the central step equals $R+1-P$. Both $R$ and $P$ are divisible by eight, so $R+1-P\equiv1\pmod 8$. The only odd signed dyadic steps are $\pm1$, and only $+1$ has this residue. Thus $e=1$ and $R=P$. The other crossing gives $Q$ in the same manner. The paths are tight by direct addition of the edge costs in the table. In the first line with $q=2$ the order from zero visits $3,4,5,6,7,1$; the initial length is $b+1$ and the bridge length $u+1$. In the second line with $q=6$ the order visits $7,5,4,3,2,1$, with initial length $u+1$ and bridge length $c+1$. All other cases use the ordinary order. These are paths for counting, not necessarily the actual spine.

The six indices have no separation three by dominance and the local units. Thus the omissions are isolated. The four forces odd neutral indices $A,D-1$ as in Theorem~\ref{thm:five430}. For a unit pair $l,r$ the other odd neutral has index $l-1$ or $r$. For a large pair it is $l-1$ or $r$ when $V<0$, and $l$ or $r-1$ when $V>0$. These alternatives follow by placing the omission next to one endpoint at dyadic distance from the other. Every even relative position is a branch or neutral. Consequently the negative gap test applies also to the terminal $2^i-1$ in index notation from the neutral at $-1$, as in Theorem~\ref{thm:fivegaps458}.

For $W_0,W_1$ all positive powers dominate all negative ones. The initial and final segments each require a positive. Thus there is at most one further positive. If $P,Q$ have opposite signs, $D>A$ and $B,C$ are outside $[A,D]$ on the same side. The pair is strictly between $A,D$ since the bridge and any pair power are negative and dominated by the positive step. Its exterior neutral collides in gap with $A$ or $D-1$. If $V>0$, both four steps and the bridge are negative, and the pair straddles the four. Its interior neutral again collides with $A$ or $D-1$.

Hence $P,Q<0$, $V\le0$. The pair and four are disjoint, since the bridge is negative or contains a dominating positive. The pair's exterior neutral must face away from the four. Both exterior gaps and the gap between groups are now occupied by neutrals. Thus $2^i-1$ must lie inside one group. The only possibility is just below the initial positive power when the initial segment has length one. Indeed, after two positive powers the sum remains strictly between the largest and twice that power with a large margin. With only one positive, once a negative power has occurred the sum stays well inside the interval between half that positive and the positive itself, until another positive occurs. Local units cannot close either margin. The first group must therefore be the four or a pair with $V<0$, since a unit pair starting at a power has no such interior mark.

For a large pair first with initial length one, suppose $W_1$ and $a=0$. The extra positive $H$ must be on the bridge. Write its sum as $H-R$, where $R$ sums the negative magnitudes on it. The first group has endpoints $l<r$ with $r$ the initial power, and odd neutral $l-1$. The four lies above the pair. The terminal from $l-1$ must lie in $[D,A)$ since the first terminal fills $[l,r)$ and the other gaps outside the four are occupied. Since $A=l+H-R$ and $D=A+P+1+Q$, the possible distances to integer indices $t\in[D,A)$ satisfy
\[
 H-R+2+P+Q\le t-(l-1)\le H-R.
\]
Separation gives $R+|P|+|Q|<H/2$. For $R>0$ the whole interval lies strictly between the consecutive powers $H/2$ and $H$, so no terminal is possible. When $R=0$, the upper endpoint $H$ is attained at $t=A-1$. This proves the extra exclusion when $c>0$.

\paragraph{Realizing $+2$ in the ordinary order.}
Assume $u=0$. For the four first take $A=Y$, $P,Q$ negative, and the terminals $Y-1,B,D$. Use a negative bridge for $W_0$, placing the pair below the four with preceding marks. For $W_1$ put the positive free power on the bridge and take the pair above with following marks. Any pair power is negative.

For a large pair first, start at $r=Y$ and descend to $l=Y+V+1$. For $W_0$, or $W_1$ with $a>0$, put any extra positive in the final segment. Take $|P|$ largest among the free negatives, and take the pair power and bridge negative. Use the pair neutral $Y$ and its terminal $Y+P$. The other terminals are $Y-1,B,D$. Here $C<Y+P<A$, since $Y-A$ is large but smaller than $|P|$. For $W_1$ with $a=c=0$, the bridge is the single positive $H$. Use the neutral $l-1$ and its terminal $l-1+H=A-1$, keeping $Y-1,B,D$. All these choices fill the seven gaps.

\paragraph{Changing the zero branch.}
The remaining possibility is the first line of the matching table with $q=2$, $u>0$, $b=0$ and $f>0$. The counting path starts at zero, goes to $A=Y$ (or another positive power), traverses the four and the $u+1$ bridge steps to branch 7, then uses the pair displacement to branch 1 at $Z$. The actual spine must go from branch 2 to branch 1 in $f+1$ steps. The value $Z$ is a sum of $5+u$ separated signed powers plus two. This needs at least $6+u$ dyadic steps, and at equality precisely those terms are required. Indeed place disjoint exponent windows of radius $k+2$ about the prescribed exponents, including exponent one, where $k=6+u$. Separation may be taken arbitrarily large. If a window is missed by a representation of at most $k$ terms, reduce modulo twice the central power. Terms above the window vanish and all terms below have total magnitude less than a quarter of the central power, whereas the prescribed sum has distance greater than half that power from zero modulo twice that power. With one term per window, equality of the terms follows from the highest differing window by dominance, taking the window centers sufficiently far apart.

Conversely take $f\ge5+u$. Use the four-first construction with initial step $Y$ and the longer bridge of $u+1$ steps. Write $W$ for the index of branch 7. The pair displacement is $V+1$ with $V<0$, so $Z=W+V+1$. Reverse the part from zero to $W$ to give the actual spine from $W$ to zero. For $W_0$, start the new path from zero with $2$, then $Y$, then all negative powers of the counting path to $Z$, including $V$. For extra steps divide the last negative power into the required number of same-sign dyadic pieces. All intermediate indices after the step two are congruent to two modulo eight, whereas the old segment and its omissions have residues zero or one: the pair lies below the four and its omission is $Z-1$. The new path stays strictly interior and is descending after $Y+2$.

For $W_1$ let $H$ be the positive bridge power. Take $H$ first, splitting this step to give the required extra steps, then $Y$, then $V$, then the remaining negative powers of the description of $Z$, and finally two. The partial sums through $H$ are below the old segment, and the subsequent ones before the last step are above the four since $H$ dominates all negatives. They are multiples of eight, whereas the old bridge indices after $D$ and the pair omission $W+1$ have residues one and two respectively. The final step cannot revisit an earlier index. In either case the remaining $a$ steps use the unused negative powers before $X$, so no new partial sum coincides with an earlier one by separation. Both constructions finish by the original final segment to $N$. All unsplit large powers and divided pieces can be taken sufficiently separated from the units for the fixed gaps. In particular the step two permits equality in the threshold even when there is no positive free power.

\paragraph{Completion and count.}
The matching alternatives now give the stated $E$: the second line cannot improve the first when both apply, since then the pair is a unit. The alternative $q=6$ has the same initial and bridge lengths as the ordinary pair-first path. For $q=2$ the necessary initial length one requires $b=0$, and the step count is exactly the condition $f\ge5+u$ just proved.

For both signs use the adjacent assignments with the indicated marks. All specified indices other than $N$ are below $X-1$, and the extra cut is valid. Delete the three omissions and all prescribed branch indices except the first in actual spine order from $[0,N-1]$. Lemma~\ref{lem:holes429} supplies the $d$ initial short branches by a traversal from $N-1$ to that first index, which is $W$ in the changed order and zero otherwise. Thus the output is $2N-1$ for both signs. Every correction in the table admits all free words except the $E$ exceptions at $+2$. Counting separated subsets as in Theorem~\ref{thm:gaps457} proves the assertion.
\end{proof}

\subsection{Nine long arms with arbitrary fixed gaps}

\begin{theorem}\label{thm:nine462}
For $X^{g_0}YX^{g_1}Y\cdots X^{g_8}YX^d$ at shift zero with intact translated continuation, fix any nine nonnegative gaps. Let $z$ count the zeros among $g_1,g_3,g_5,g_7$. Put
\[
 F=\{i\in\{1,3,5\}:g_i+g_{i+1}+g_{i+2}=0\}.
\]
Take $t=2$ if $1,5\in F$, $t=0$ if $F$ is empty and $t=1$ otherwise. Define
\[
 s=9+\sum_{i=0}^4g_{2i}-z+t,\qquad m=s-2.
\]
Both counts of Theorem~\ref{thm:constant429} have the same leading constant
\[
 \boxed{\displaystyle C=C_-=\frac{K2^m-E}{s!}.}
\]
The following table gives $K$ as the cardinality of the indicated set of integral corrections.
\[
\begin{array}{c|c|c|c}
 t&z&\text{corrections}&K\\\hline
0&0&-4,-2,0,2,4&5\\
0&1,2,3,4&[-4-z,4+z]&9+2z\\
1&2&-3,-1,1,3&4\\
1&3,4&[-1-z,1+z]&3+2z\\
2&4&-2,0,2&3
\end{array}
\]
For $t=0$ or $(t,z)=(1,4)$ take $E=0$. For $t=1$ and $z=2,3$ take
\[
 E=2-B_0(g)-B_1(g)
\]
with the two finite binary tests below. For $t=2$ use the following closed formula in order:
\[
 E=\begin{cases}
 5&m=5,\\
 4&m>5,\ g_8=0,\\
 2m+1+3[g_4>0]&g_8>0.
 \end{cases}
\]
\end{theorem}

\paragraph{Definition of the two tests.}
Write $n=9+\sum g_i$, $N=d+n+4$. Number the long branches $1,\ldots,9$ in prepending order, with vertex 0 the virtual endpoint $N$. Work in the scaled indices of Theorem~\ref{thm:seven460}. Use
\[
 b=(2n+10)(2+\lfloor\log_2(16n+32)\rfloor),\qquad
 N=3+\sum_{i=1}^s \sigma_i 2^{(s+1-i)b},
 \qquad \sigma_i=\begin{cases}1&i\le 2+w,\\-1&i>2+w.\end{cases}
\]
For $w=0,1$, $B_w$ is one if the following list has a solution, zero otherwise. No variable short prefix is searched.
\begin{enumerate}
\item Use the surviving graphs for correction three below. In the path expanded as described below, go from the long branch of index zero to $N$. Distribute the $s$ specified signed powers bijectively over the large steps. Require distinct indices in $[0,N]$. A separate marked match steps by one, a separate unmarked match by its signed power plus one, and the four uses two signed powers separated by a step of one.
\item For each matched pair try both orientations $(v,r)$ of its indices and $o=v\pm1$ with $|o-r|$ dyadic. Omit $o$ and mark $\min(v,o)$. Require four distinct omissions in $[0,N)$ disjoint from the path. Complete the actual segments of lengths $1+g_i$ for odd $i$ with positive gap by signed dyadic steps, with new internal indices in $[0,N)$ distinct and avoiding everything already specified.
\item Sort the nine long indices and append $N$. Each of the nine resulting half-open gaps must contain exactly one mark after adding five terminal marks. Assign one each to the sources $-1$ and the four existing marks, at nonzero dyadic index distance from its source.
\end{enumerate}
All loops are finite. Equivalently the last step matches sources to vacant gaps containing a point at the required distance. The reference evaluator in \texttt{anc/binary462/constants.py} also prunes a displacement if its minimum signed binary weight exceeds the remaining steps. The weights satisfy $h(0)=0$, $h(1)=1$, $h(2v)=h(v)$ and $h(2v+1)=1+\min(h(v),h(v+1))$ by combining or cancelling equal powers. Adjacent weights differ by at most one, so the even of $v,v+1$ is always a minimizer, justifying the low-bit rule.

\begin{proof}
All powers in a leading description are separated by sufficiently large fixed exponent gaps and from exponent zero. The counting and uniqueness arguments in Theorem~\ref{thm:seven460} apply with correction of absolute value at most eight, using modulus 32. A path costing less than $s$ or with a missing, bounded or insufficiently separated power at cost $s$ contributes only $O_g((\log T)^{s-1})$ lengths. A leading description has its two largest powers $X>Y$ positive. Read the remaining signs in decreasing order of magnitude. We call them the free word.

\paragraph{Graph certificate.}
Use the negative order and the strengthened pairing as in Theorem~\ref{thm:seven460}. Join $i,i+1$ for even $i=0,2,\ldots,8$ at cost $1+g_i$, and for odd $i$ with zero gap at cost one. These edges have zero correction. Choose $q$ among the nine long branches to have index zero, and perfectly match the other eight. A matching edge parallel to a zero-gap odd edge costs zero with corrections $\pm1,\pm2$. Other matches cost one with correction $\pm1$, with a bounded separation of two saving a power if used. Enumerate simple paths from vertex 0 to $q$ up to cost $s$. Reject on any strict saving and otherwise intersect the correction sumsets of all tight paths. A parallel edge of larger cost can be dropped.

The file \texttt{graph.py} verifies that every graph has a path in budget and that the unions of the intersections give the table. It runs over $512\cdot9\cdot105=483840$ graphs. It checks the following extra facts.
\begin{itemize}
\item For $t=2$ only $q=9$ and matches $13,24,57,68$ survive.
\item For $t=1,z<4$ at correction three there is a unique crossing pair of matches $(i,i+2),(i+1,i+3)$ with $i\in F$. Of the other two matches exactly $z-2$ are marked. Replacing the crossings by edges $(i,i+1),(i+2,i+3)$ gives, with the two remaining matches and the even segments, a single spanning path.
\end{itemize}
Increasing a positive even gap raises the budget by one and any simple path cost by at most one. Increasing a positive odd gap has no effect. Thus all these upper restrictions persist. The table will be attained subject to the losses stated.

In the expanded path the four may be read in either direction. Shortcut across either crossing, retaining the other outside step of the four. Both paths are tight by addition. At correction three the two separate corrections and the crossing correction must each be $+1$, since at most one separate correction can be even and the sum is odd. As in Theorem~\ref{thm:seven460}, the central step is congruent to one modulo eight and hence equals one. For two fours take the shortcuts independently. The two alternatives in either four have equal correction by fixing the other shortcut. Thus the central steps are the corresponding units $e,f$, and $e+f$ is the total correction. The outside powers are distinct at leading order by using opposite shortcuts and the forced equality of each shortcut power to the corresponding outside power.

In these expanded paths no long indices differ by three or two. Indeed only isolated units can occur without a large term between long indices. Hence no consecutive omissions or two-even pairs occur. Each omission has exactly the mixed form in the test. In a four
\[
 B=A+P,\quad C=B+e,\quad D=C+Q
\]
the omissions are $A+e,D-e$, since the alternatives are occupied. The odd marks are $A+(e-1)/2,D-(e+1)/2$. All even relative positions are occupied by branches or neutrals. The adjacent-terminal count therefore forces the gap condition, including the terminal of $-1$. Conversely the adjacent assignments of Theorem~\ref{thm:nine432} suffice, for both signs whenever the last cut can be shortened to $X-1$ and the specified branches and omissions lie below that cut. In all constructions delete the four omissions and the $n-1$ fixed branches other than the first from $[0,N)$. This leaves $d+1$ indices. Lemma~\ref{lem:holes429} supplies the remaining traversal with any common surviving start distinct from the two fixed entry indices.

\paragraph{No four or one four.}
Use $q=9$ in ordinary spine order. Take four pairs if $t=0$. Otherwise choose a four from $F$ and use the remaining two pairs. Between consecutive groups use the specified even segment, and include $Y,X$ in the initial and final segments respectively unless the four rule below changes the start. Each pair with odd gap zero contributes a chosen correction $\pm1,\pm2$. A pair with positive odd gap contributes one free signed power and a chosen correction $\pm1$. The split construction and both conventions for marks are exactly those of Theorem~\ref{thm:seven460}. A four contributes two free steps and one signed unit. Counting slots gives $s$ powers and summing the correction sets gives the displayed table.

Without a four reserve the three largest free magnitudes for the three bridges, one each. The pairs are disjoint by dominance. Use preceding marks and send $-1$ to $X/2-1$. With one four use the five ordinary rows of the terminal table of Theorem~\ref{thm:seven460}. For a positive unit use two positives or a negative larger than a positive followed by that positive. For a negative unit use two negatives if possible, otherwise start with a free positive and use $P=Y$ with the sole negative as $Q$ if available and another positive otherwise. Reserve the two largest remaining interior magnitudes for the two bridges. Both pairs then miss each other and the four's indices and marks. Indeed any comparison across groups retains at least one bridge term, larger than both pair powers. The remote marks $0,X/2-1,D+2Y$ when used are outside both pairs, and in the row using $Y-1$ the pairs before $P=Y$ lie below it and those after lie above. Insert each pair with following marks if the existing mark in its gap is below it and preceding marks otherwise. Within split segments the smallest nonzero partial coefficient is bounded below for fixed gaps as in Theorem~\ref{thm:gaps457}.

Only the all-negative free word and the word positive just at its largest magnitude can require a different construction for a positive unit. Use the negative unit whenever its correction sum permits. For $z=2,3,4$ the remaining totals are respectively $\{3\},\{3,4\},\{4,5\}$. For totals four and five choose a pair of displacement two. Give the four the largest two free terms $P,Q$ in that order and use the special distance-two table of Theorem~\ref{thm:seven460} with this pair. All other free steps are negative. Give each bridge a larger magnitude than the remaining pair power, if any. The table still works if the other pair intervenes. Indeed, writing $l,l+2$ for the chosen pair, the displacement between $D$ and $l$ when the four comes first, or between $l$ and $A$ otherwise, has negative direction along the path and magnitude between $8$ and $|Q|/4$. This preserves the strict inequalities of that table. The additional pair is separated from both groups by bridge dominance. It also misses the exceptional terminal $l-Q$ or $l\pm P$, since comparison with its endpoints retains the nonzero bridge sum between the pairs even if a larger term cancels. Insert it by the same gap rule. This proves all claims except the two tests and the two-four case.

\paragraph{Exactness and transfer of the two tests.}
For the exceptional words all positive powers exceed all negative magnitudes. We justify both the finite spacing and the use of a single sign. In the test one can regard each additional dyadic step of the unlisted odd segments, each of the four distances to an omission and each of the five terminal distances as a signed power variable. Once orientations and orders are chosen, all requirements are comparisons of sums of these powers, the prescribed powers and bounded units. There are at most $n+9$ auxiliary exponents. Each comparison after subtraction has sum of absolute coefficients including the constant less than $16n+32$, by writing each index as one path prefix plus at most one local offset and one terminal step, with at most three unit corrections on the expanded path.

Include exponent zero. Divide the sorted exponents into groups at distances at least $b/(2n+10)$. No group contains two distinct prescribed exponents, counting zero as prescribed. In a comparison the highest group with nonzero contribution determines the sign, since its smallest power exceeds the entire lower contribution. Keep all within-group offsets. Write $D=b/(2n+10)$. Between consecutive prescribed exponents keep every within-group distance unchanged and initially set every separating distance to $D$. The resulting span is at most $(2n+10)D=b$, since there are at most $2n+10$ distances in total. There is at least one separating distance in this interval. Add the entire surplus of the desired spacing over the resulting span to any one such distance. This realizes every prescribed spacing at least $b$ without changing the groups. Groups above the last prescribed exponent can be translated with it. This preserves equality and strict order in both directions. The same argument works with the additional comparisons to the largest power minus one. Thus the tests describe the leading keys exactly, regardless of the variable prefix. The Hamiltonian lemma need only be applied at sufficiently large actual lengths.

Finally take any successful negative list and replace its very last step into $N$ by a new positive power $X'$ arbitrarily larger than the old $N$. That last step belonged to the even segment ending at vertex 0 and was positive. The ordered word is unchanged since all positives precede all negatives. Keep every other index and mark. All now lie below $X'-1$, with the same gap assignments for either cut. The spacing argument transports this common construction to every sufficiently separated representative of the word. This proves the asserted equality even when the zero branch has changed.

\paragraph{Two fours.}
Write $i=1+g_8$, $j=1+g_4$, $k=1+g_0$ for the initial, bridge and final lengths. Use the four $A,B,C,D$ above followed by $E',F',G',J$ with signed steps $R,f,S$. Thus $A$, $E'-D$ and $N-J$ are sums of $i,j,k$ powers. Call these three lists the segments. The initial and final sums must be positive. Read $+$ and $-$ in decreasing magnitude in the free word. The following is the complete exclusion rule.
\begin{enumerate}
\item At zero there is no exclusion. At $-2$ exclude just the all-positive word.
\item At $+2$ exclude the words with no positives, one positive in first place only, or two positives in the first two places only. If $m=5$ also exclude $++++-$.
\item If $i>1$, at $+2$ exclude every word with just one positive or with just two positives including the first letter. If also $j>1$, exclude the three words beginning $-++$, $+++$ or $++++$ and continuing entirely with negatives.
\end{enumerate}
Taking unions gives exactly the displayed $E$, including the loss at $-2$.

\paragraph{Bounded verification of this rule.}
Truncate each segment to its largest two magnitudes if longer. Set
\[
 M=[i>1]+2[j>1]+4[k>1],\qquad p=5+[i>1]+[j>1]+[k>1].
\]
The truncated free word has length $p$. The leading two positives survive. The order of all long indices and forced marks survives because a difference is a consecutive sum of steps with bounded unit offsets. Every segment in such a sum occurs in full. To test a vacant gap $[l,r)$ against a source $v$, check whether the integer distances from $v$ to that gap contain a power of two. This is unchanged by truncation. Indeed each endpoint difference, including the possible adjustment by one, is a signed sum of distinct powers with a bounded offset. More explicitly, for a vacant gap $[l,r)$ and a source $v$ outside it, the integer distances form the closed interval
\[
 \begin{cases}
 [l-v,r-1-v] & v<l,\\
 [v-r+1,v-l] & v\ge r.
 \end{cases}
\]
The last available index is $r-1$, so a power attained only at $r$ cannot certify this gap. The comparison of each endpoint in absolute value to neighboring powers is fixed by its largest term and the sign of the second term if present, otherwise by the offset. The two largest terms of each difference survive. The same applies to the shortened cut $X-1$ with $X$ last, since the other indices then omit $X$. This proves invariance also under restoring arbitrary smaller terms in any segment already having two larger terms.

For sufficiency put the largest magnitude in the initial segment first and in the final segment last, both positive. All partial sums are interior. For example an interior bridge prefix can cross zero only if its dominant term from the start is negative, which would also make one bridge endpoint nonpositive. Apply the same argument from the other end for the upper bound. No internal segment point meets an omission, as any comparison with a long index includes a nonempty sum of distinct powers. The only possible local coincidences within the fours are excluded by the displayed unit offsets.

The certificate \texttt{verify.cpp} with \texttt{base.h} uses all eight masks $M$. It loops over each of the $2^p$ words and each correction. Use powers $64,64^2,\ldots,64^{p+2}$, sufficient for the preceding comparisons since the unit offsets in any tested difference have absolute value at most six. For each permutation respecting the two positive segment leaders, try the possible units of the given sum. Sort the nine cuts including zero and append $N$, or $X-1$ for a common test with $X$ last. Reject repeated gaps of the four forced marks. Match the five sources including $-1$ bijectively to the vacant gaps by the distance test. For an excluded word even the negative test fails. For every other word the common test succeeds, with one family treated below where the negative test succeeds. Ordering a two-term bridge by decreasing magnitude loses no endpoint information. Across all masks the verifier checks $3\cdot 2^5(1+2)^3=2592$ base cases, including 83 exclusions and four cases requiring the separate positive construction.

For clarity we detail how the finite checks cover arbitrary lengths.
\begin{itemize}
\item Every excluded word stays excluded upon truncation. In particular deletion from a leading run of at most four positives only shortens that run, and deletion from $-++$ followed by negatives leaves at most one positive or the two leading positives if the initial minus is lost. The exceptional length-five rule involves no deletion.
\item Conversely try the first $p$ free letters, putting every remaining letter into surplus slots of the three segments. If this gives a common test, the preceding invariance applies. If the first $p$ letters are exceptional for the negative correction and all subsequent letters are positive, use the separate construction below.
\item For a failing prefix with an admissible extension, the verifier tries retaining the first $p-h$ letters and selecting $h=1$ or $2$ occurrences of the desired sign in the rest, positive at $+2$ and negative at $-2$. It requires all retained terms of every two-term segment to come from before these $h$ selected letters. Indeed the first $p-h$ letters are all retained. Every unused letter therefore has rank greater than $p-h$, whereas both powers retained in each doubled segment come from the initial block of powers ending at free rank $p-h$. The two leading powers also precede every free letter. Consequently every unused magnitude is smaller than both retained magnitudes in every segment with surplus slots, even if it precedes a late selected letter. Restoring these terms in any distribution respecting the segment lengths preserves the two largest terms there. The check succeeds for at least one choice. Only the number of desired signs in the suffix matters, capped at five: for $+2$ all prefix conditions use at most the first four positions and the total positive count up to four, and for $-2$ only the presence of another negative matters. The loop tests suffixes of one through five pluses and a minus, as well as redundant mixed cases. A zero count with no change of status needs no repair.
\end{itemize}

\paragraph{The separate positive placement.}
At correction $-2$ with $j>1$ the free word beginning with a single minus and continuing with pluses has the negative certificate above, extended with positive terms in surplus slots. We give a different positive order. In positions relative to two, give the first long branch index $U-1$, where $U$ is one of the positive powers below the sole negative magnitude $Z$. Its neutral and terminal are at relative positions $-2,-1$. Use $i$ small positive powers to reach $A$. Take $P=X$, $R=Y$, $e=-1$, $f=1$. Use the bridge steps $-1,-Z$ followed by $j-2$ small positives. Use the remaining small positives for $Q,S$ and the $k$ final steps. The initial offset and the bridge unit sum to $-2$ and the two four units cancel.

The order after $U-1$ in increasing index is
\[
 A,\ E',\ C,\ B,\ D,\ F',\ G',\ J.
\]
Here $X>Y>Z$ and $Z$ dominates all smaller terms. The extra bridge point $D-1$ misses the omission $D+1$, and after subtracting $Z$ the remaining bridge increases to $E'$ below its omission $E'+1$. All other nonlocal collisions are excluded by separation. The four odd sources and their terminals are
\[
\begin{array}{c|cccc}
 v&A-1&D&E'&J-1\\\hline
 t&C&D-1&E'-1&F'
\end{array}
\]
with distances $X,1,1,S$. They fill the eight gaps between successive long indices. Before the first long index send each even position $2x$ to $2x+1$, and after the last send it to $2x-1$. Apply the adjacent assignments in the eight internal gaps. The initial terminal at $-1$ gives the required positive alternation. This supplies the other sign, with a common prefix endpoint by the bounded-deletion lemma.

Finally each admitted key contributes $(\log_2 T)^s/s!+O_g((\log T)^{s-1})$ by choosing separated exponents. The graph bound covers every negative key and the common constructions attain precisely the retained keys. This proves the theorem.
\end{proof}

For example all nine gaps zero give $91/7!=13/720$ as in Theorem~\ref{thm:nine432}. Changing only $g_4$ to one gives $188/8!=47/10080$. In the one-four case $(0,0,0,0,1,0,1,1,0)$ the evaluator gives $s=9$, $K=9$, $E=1$, hence $1151/9!$.

\subsection{A symbolic correction bound and a recursion for arbitrary odd chains}

Keep the prescribed interface, notation and counts of Theorem~\ref{thm:odd427}, with $r\ge2$. Mark the pair $(2j-1,2j)$ if $g_{2j-1}=0$. The graph $F$ of Theorem~\ref{thm:sharp428} joins consecutive marks when their intervening gap is zero. Let $t$ be its matching number, so $t$ counts the maximum number of disjoint fours on these pairs. All parameters other than $d$ are fixed. Write
\[
 \alpha=z-t,\quad s=H-\alpha,\quad m=s-2,\quad
 p=r-z,\quad u=z-2t,\quad R=r+z-3t=p+t+2u.
\]
In particular $t$ can be computed along the chain. Start with $t_0=t_1=0$. At pair $j\ge2$ take $t_j=t_{j-1}$ if there is no edge from $j-1$ to $j$, and otherwise take
$t_j=\max(t_{j-1},1+t_{j-2})$. This follows by separating matchings according to their last edge. Put $t=t_r$.

\begin{theorem}[Correction bound for arbitrary gaps]\label{thm:budget464}
Except for $O_g((\log T)^{s-1})$ lengths through $T$, every negative placement has a description
\[
 N= X+Y+\sum_{i=1}^m w_i x_i+\delta,\qquad
 X>Y>x_1>\cdots>x_m,\quad w_i\in\{-1,1\},
\]
with powers of two separated by any prescribed sufficiently large fixed exponent spacing, also from exponent zero, and
\[
 \delta\in {\cal D}=
 \begin{cases}
 \{-R,-R+2,\ldots,R\}&u=0,\\
 [-R,R]\cap\mathbb Z&u>0.
 \end{cases}
\]
Thus $s!C\le s!C_-\le K2^m$, where $K=|{\cal D}|$. These bounds require no enumeration of matching graphs.
\end{theorem}

\begin{proof}
Use the auxiliary graph from the virtual endpoint to the zero branch, with the $r$ negative matching edges of cost one and the even spine segments of costs $1+g_{2j}$. The total cost is $H$. The graph consists of a path and possibly cycles. Matching displacements are signed powers plus a unit, or bounded, by the strengthened pairing in Theorem~\ref{thm:seven431}. For a matching edge coincident with a mark the displacement is $\pm1$ or $\pm2$.

Select a maximum independent set of $\alpha$ marks in $F$. We repeat the saving argument of Theorem~\ref{thm:sharp428}, keeping track of equality. Charge each selected mark meeting a cycle exactly once to an endpoint on a cycle, even when its endpoints lie on different cycles. Remove all such marks from the subsequent path scan, including any with one endpoint on the path. Thus the scan processes only selected marks with both endpoints on the path. A cycle of $v$ vertices costs at least $v$. Equality in the total cycle charge would force every vertex of every cycle to be selected and every spine edge there to have cost one. Its endpoints would belong to two adjacent selected marks, impossible. Thus cycles give a strict saving and can be discarded at leading order.

Traverse the path from the virtual endpoint. At the first endpoint of a selected mark jump to its other endpoint, charging also every selected mark whose first endpoint is skipped. Ignore second endpoints already charged. A jump spanning one edge replaces a matching edge by a bounded displacement and saves one. A longer jump over $L$ edges of cost $h$ uses one actual dyadic step and saves $h-1$. It charges at most $L$ marks, and at most $L-1$ if $h=L$. Indeed in the latter case charging $L$ would select every vertex of the segment, including the destination, contrary to the presence of a unit spine edge. Savings therefore cover all charges. Any strict saving gives fewer than $s$ powers. From now on every charge is tight, and the shortened path costs $s$. A bounded displacement on any remaining cost-one matching edge also gives a strict saving.

\paragraph{Counting unselected marks.}
There are $t$ unselected marks. Each has an endpoint strictly inside a longer jump. Otherwise both endpoints survive on the shortened path. The subpath joining them costs at most one, since their direct dyadic step would otherwise save a power. Neither endpoint is incident to a zero-cost edge, since those edges are selected marks. Hence the subpath must be a single edge. It cannot be an even spine segment or a selected jump, and a coincident matching edge is bounded, already excluded.

A longer jump has at most one interior vertex available to unselected marks. Indeed it charges $h-1\ge L-1$ selected marks, of which at least $L-2$ have their first endpoints among the $L-1$ interior vertices. The marks have disjoint endpoints. Thus there are at least $t$ longer jumps. Each removes at least one matching edge by alternation. If $a$ counts one-edge jumps and $b$ counts matching edges removed by longer jumps, then
\[
 b\ge t,\qquad a\le\alpha-t=u.
\]
The surviving $r-a-b$ matching edges each contribute a signed unit correction. The $a$ bounded jumps each contribute at most two in magnitude. Consequently
\[
 |\delta|\le r-a-b+2a=r-b+a\le r-t+u=R.
\]
If $u=0$, then $\alpha=t$ and the $t$ or more longer jumps each charge exactly one mark. Hence there are exactly $t$ jumps, each with $h=2$ and $L=2$, removing exactly one matching edge. This gives the claimed parity.

Expand the retained spine segments. Bounded exponents and close exponent pairs cost one logarithmic degree. Every retained vertex is an actual index in $[0,N]$, so the top two powers are positive as in Theorem~\ref{thm:seven460}. A modulus larger than $2R$ dividing all powers recovers the correction. Uniqueness of the separated signed digits and the usual exponent count give the result.
\end{proof}

\begin{theorem}[A recursion on signed digits]\label{thm:rec464}
For each $\delta\in{\cal D}$ and each count $B=A,A_-$ one can compute integers $f_{B,\delta}(h,q,c)$ by the following recursion. Here $q$ is a state of the deterministic low-to-high binary test for $B$ in Theorem~\ref{thm:constant429}, $c=0,-1$ is the carry and $h$ is the number of free signs still to be read. With $q_0$ the initial state, put $M=N-d$ and choose $b$ sufficiently large as below. Write $D=2^b$ and let $T(q,v)$ read exactly $b$ low-first bits of $v$, including high zero padding in the block. Put
\[
 U_\epsilon(q,c)=
 \left(T(q,(\epsilon+c)\bmod D),\left\lfloor(\epsilon+c)/D\right\rfloor\right).
\]
Suppressing the subscripts on $f$ and writing the pair of arguments as a state $v$, use
\[
 \begin{split}
 f(0,v)&=[\text{the first component of }U_+(v)
             \text{ accepts after reading one further bit }1],\\
 f(h+1,v)&=f(h,U_+(v))+f(h,U_-(v)),\\
 v_\delta&=\left(T(q_0,(\delta-M)\bmod D),\lfloor(\delta-M)/D\rfloor\right).
 \end{split}
\]
Here $+,-$ mean $+1,-1$. Then for $C_A=C$ and $C_{A_-}=C_-$,
\[
 \boxed{\displaystyle s!C_B=\sum_{\delta\in{\cal D}} f_{B,\delta}(m,v_\delta).}
\]
The same recursion counts the deficit $s!(C_--C)$ by using the product test accepting just the negative-only lengths. Once the tests and block transitions are available, the recursion takes $O(m|Q|+K)$ integer additions and lookups for $|Q|$ states, since the table is shared by all corrections. This operation count excludes constructing and determinizing the automata, precomputing the block transitions and the initial states $v_\delta$, and the bit cost of arithmetic. The size of the underlying test may depend heavily on the gaps.
\end{theorem}

\begin{proof}
Choose $D>2(M+R+1)$ and $b$ large enough for the constant-run threshold of Theorem~\ref{thm:integral435} for both tests, with at least that many bits to spare beyond the bit length of $M+R+1$. Increase the separation to ensure uniqueness as above. Membership is constant for each separated word and correction. Indeed the low block writes $\delta-M$ modulo $D$, with the indicated carry. A free block has value $1,0,D-1$ or $D-2$. Lengthening any gap simply extends a constant run already at the threshold, also for the low block by the choice of $b$. The next-to-largest positive block absorbs either carry and the top power writes a single final one. This argument works independently at each spacing, so one may use consecutive powers of $D$ starting at $D$ itself. Use the canonical binary test with the padding convention of Theorem~\ref{thm:constant429}.

The free word $w_1,\ldots,w_m$ is indexed by decreasing magnitude, whereas the binary test reads the least significant block first. Explicitly, the representative is
\[
 d=(\delta-M)+\sum_{j=1}^{m}w_{m+1-j}D^j+D^{m+1}+D^{m+2}.
\]
Thus the free signs enter in the order $w_m,\ldots,w_1$. Conditioning on the next sign gives the displayed recurrence. Every accepted key contributes $(\log_2 T)^s/s!+O_g((\log T)^{s-1})$. The preceding theorem bounds all other lengths. This proves the formula and the product assertion.
\end{proof}

\begin{lemma}[Moving the last step]\label{lem:move464}
For any $t$, every accepted leading negative key whose positives all precede its negatives in decreasing magnitude is also a common key.
\end{lemma}
\begin{proof}
Use an arbitrarily separated representative avoiding the lower-order exceptions of Theorem~\ref{thm:budget464}. The first edge from the virtual endpoint cannot be bypassed, since that endpoint has no mark. Thus the last actual step into $N$, read in spine order, is a positive power of the key. Replace that step by a power $X'$ arbitrarily larger than $N$. The new total $N'$ has the same key since the moved term stays in the initial positive block.

Write $a=N-P$, where $P$ is the old last step, so $N'=a+X'$. Choose $X'>4N$ with the required exponent separation. Work in positions relative to $1+p$ for sign $p$. Keep all old arm assignments in these relative coordinates. For the negative sign send each appended short branch $2j$, $N\le j<N'$, to $2j+1$. For the positive sign use
\[
 2j\longmapsto
 \begin{cases}
 2j+1 & N\le j<X'-1,\\
 -2 & j=X'-1,\\
 2j-1 & X'\le j<N'.
 \end{cases}
\]
The middle distance is $2X'$. These new terminals exhaust $-2$ and the odd positions from $2N+1$ through $2N'-3$. After ignoring neutrals, the old final terminal is followed by an alternating sequence starting and ending with a branch. The extra terminal at $-2$ gives the required initial sign. This also works when $a=0$ and the last range is empty.

The fixed spine is unchanged except for the new join of scaled length $X'$. Let $m_0=2r+1+\sum_i g_i$ be the number of fixed branch indices and $d'=d+N'-N$. Delete the $r$ omissions and all fixed branch indices except the entry point. The remaining $N'-(m_0-1)-r=d'+1$ indices are the same for both signs. Lemma~\ref{lem:holes429} gives a single traversal from any other surviving index to that entry point, supplying the variable short prefix and a common output. Constancy on separated representatives in Theorem~\ref{thm:rec464} finishes the proof.
\end{proof}

\begin{theorem}[Arbitrarily many pairs with at most one disjoint four]\label{thm:one464}
For any fixed gaps with $t\le1$ one has
\[
 \boxed{\displaystyle C=C_-=\frac{K2^m-E}{s!}.}
\]
If $t=0$ or if $t=1$ and $u\ge2$, then $E=0$. Otherwise $t=1$, $u=0$ or $1$, and
\[
 E=2-B_0-B_1.
\]
Here $B_j$ tests the negative order at correction $r-1$ with exactly the first $j$ free signs positive in decreasing magnitude. Use the single representative of Theorem~\ref{thm:rec464}. The number of exceptional tests is independent of the number of arms and the sizes of the gaps.
\end{theorem}

\begin{proof}
For $t=0$ use the ordinary order from zero with $r$ pairs. Reserve the largest $r-1$ free magnitudes for the intervening segments, one per segment, after starting with $Y$ and reserving $X$ for the last step. Each positive odd gap requires one signed power with a unit correction. Each zero odd gap contributes $\pm1$ or $\pm2$. Use the pair and split constructions of Theorem~\ref{thm:seven460}. Two pairs are separated by a sum containing a reserved magnitude larger than both widths. Give every pair preceding marks and send $-1$ to $X/2-1$. The correction sumset is $\mathcal D$: the sum of $p$ signed units is a parity interval, and adding one set $\{\pm1,\pm2\}$ fills the entire interval when $p\ge1$. Two such sets alone also fill their interval. This proves the claim since $r\ge2$.

For $t=1$ the cases $r=2,3$ follow from Theorems~\ref{thm:fivegaps458} and~\ref{thm:seven460}, including their identification of the two exceptional words. Take $r\ge4$. Select one edge of $F$ and group its two pairs into a four. There are $p$ large pairs, $u$ bounded pairs and $r-2$ bridges between successive groups. The four contributes two free powers and a unit $e$. Including the two outer segments gives exactly $s$ large powers. The correction set is the sum of $p+1$ signed units and $u$ copies of $\{\pm1,\pm2\}$, hence precisely $\mathcal D$.

\paragraph{Ordinary words.}
Use the five ordinary rows for the four in Theorem~\ref{thm:seven460}. For $e=1$ select two free positives, or a negative and a smaller positive in magnitude. Only the stated two words can fail this selection. For $e=-1$ use two negatives if available. Otherwise start with a free positive and put $P=Y$ in the four, taking the sole negative for $Q$ if present and another positive otherwise. Reserve $X$ last. There are enough slots since $m\ge 2+(r-2)+p$. Assign the largest $r-2$ remaining interior magnitudes to the bridges, one each, then distribute the rest as prescribed by the segment lengths.

Any comparison from a pair endpoint to another group retains a full bridge power larger than all pair widths. Other full powers cannot cancel the largest term, and the units are bounded in number. Thus the closed pair intervals are disjoint and miss the four and its local marks with a large margin. The remote marks $0,X/2-1,D+2Y$ when used are outside all pairs. In the row using $Y-1$, all steps outside the four are positive apart from local corrections, so the pairs before $P=Y$ lie below this mark and those after lie above. Insert the pairs one at a time. If the old mark is below the inserted interval use following marks, otherwise preceding marks. The new marks lie within one unit of the inserted interval, preserving separation for all remaining insertions. A partial split of a power in gap $g$ has nonzero coefficient at least $2^{1-g}$ in absolute value. Increasing separation for the fixed gaps precludes nonlocal coincidences of intermediate points and omissions.

\paragraph{The two words.}
Use $e=-1$ whenever possible. For $u=0$ the only remaining total is $R=r-1$. For $u>0$ the remaining totals are $R-1,R$, since the other pairs fill their entire interval ($p+u=r-2\ge2$). At $R$ give every bounded pair displacement two. At $R-1$ change one of these to one. Thus whenever there is still a displacement two, select one such pair, with endpoints $l,l+2$.

Take $P=w_1x_1$, $Q=-x_2$ in the four and start with $Y$, ending with $X$. All remaining free powers are negative. Reserve bridge magnitudes as before. Use the special distance-two table of Theorem~\ref{thm:seven460} on the four and the selected pair. If the four comes first then $8<D-l<|Q|/4$; otherwise $8<l-A<|Q|/4$. Indeed the displacement between the groups contains a negative bridge and only smaller-scale terms than $|Q|$, up to bounded units. These are the same strict inequalities used in that table. Any extra pair misses the terminal $l-Q$ or $l\pm P$: subtracting the terminal from either endpoint retains a full bridge term between that pair and the selected pair, even if a four term cancels. The other marks are local or remote as above. Insert every remaining pair by the same gap rule. The adjacent assignments with cuts $N,X-1$ and the bounded-deletion traversal now give both signs.

The only cases left are $u=0$ at $R$ and $u=1$ at $R-1$, both at correction $r-1$. Each of the two words has all positives first. Lemma~\ref{lem:move464} therefore makes its negative test sufficient as well as necessary. Counting the surviving keys proves the formula.
\end{proof}

Thus a possible difference between the leading constants requires at least two disjoint fours and a negative sign preceding a positive sign in decreasing magnitude. The recurrence does not assume equality in that range.

\subsection{Mixed signs with several fours}

Use the notation of Theorem~\ref{thm:budget464}. Fix a maximum matching of the mark graph. In spine order from zero to the virtual endpoint this gives $t$ fours, $u$ bounded pairs and $p$ large pairs. We call a pair bounded when its odd gap vanishes. The positions of these groups are prescribed. Write
\[
 {\cal S}_{p,u}=p\{-1,1\}+u\{-2,-1,1,2\}
\]
for the Minkowski sum, using $\{0\}$ for an empty sum. A mixed word below means that a negative precedes a positive in decreasing magnitude. By Lemma~\ref{lem:move464} we only have to compare the two tests on such words.

\begin{lemma}[Two groups with intervening steps]\label{lem:packet466}
The following local arrangements are possible for every sign word on the indicated number of large powers. Use the preceding-gap convention of Theorem~\ref{thm:central444}.
\[
\begin{array}{c|c|c}
 \text{groups in prescribed order}&\text{corrections}&\text{powers}\\\hline
 \text{four, four}&(-1,+1)&5\\
 \text{bounded pair, four}&(+2,+1)\text{ or }(-2,+1)&3
\end{array}
\]
In the second row either pair correction may be prescribed. The groups need not be adjacent. One of the powers is a connecting step. All other steps between the groups, including additional pairs but no additional fours, may be assigned sufficiently smaller magnitudes. Assign the powers of the intervening large pairs below the magnitudes of their intervening bridges. Reflection gives the following-gap convention with negated corrections.
\end{lemma}
\begin{proof}
First suppress the extra steps. The file \texttt{anc/binary467/packets.py} tests the $32+8+8$ words by permuting the magnitudes $256^2,\ldots,256^{k+1}$ with their prescribed signs. For two fours the order $(-1,+1)$ is fixed for all $32$ words. Use the ordinary triples on the fours. For a pair at $l,l+2$ omit $l+1$ with odd source $l$. For each odd source try offsets of either sign with magnitude one, two, or half, once or twice a listed magnitude, forbidding the exact connecting magnitude. If there are $f$ long indices, count the number of long indices at most each source and terminal. Require the resulting numbers to be exactly $0,\ldots,f-1$. The same offsets work when the connector is perturbed by $0,256,-256$, with identical terminal gap numbers.

Only comparisons of a source or terminal with a long index are needed. After doubling, coefficients on the listed powers have magnitude at most six and the constant has magnitude below 32. Across the connector its coefficient cannot vanish, by the forbidden offset. On the same side the perturbation cancels. Thus the comparisons persist by dominance for arbitrarily separated powers and all sufficiently small intervening displacements, including bounded corrections. The exterior marks are within four times the largest internal magnitude of the group interval.

To restore the intermediate pairs put the connecting power in the first intervening bridge. An endpoint of an inserted pair differs from every old long index or mark by a sum retaining the connector or a larger-scale nonzero term, or by a sum retaining a smaller bridge between that pair and the second group. Indeed an old terminal offset uses only a unit-scale or listed magnitude, never a smaller bridge. In the latter case the largest surviving smaller term dominates the pair width. Hence each pair lies in a single old gap and misses its mark. Different inserted pairs are separated by the same bridge argument. Apply the insertion rule of Theorem~\ref{thm:one464}, including in the exterior intervals: for a preceding arrangement the unmarked rightmost interval takes preceding pairs, and dually on the left for a following arrangement. For the following convention apply the preceding construction to the negated sign word and reflect about branch index $a$. The physical reflection $x\mapsto4a-x$ sends branch index $j$ to $2a-j$ and odd index $h$ to $2a-h-1$, since their coordinates are $2j$ and $2h+1$. It exchanges preceding and following gaps, preserves distances and negates the corrections without reversing spine order. This proves the lemma.
\end{proof}

\paragraph{Combining arrangements.}
A packet will mean one of the local arrangements of Lemma~\ref{lem:packet466}. For a sequence of disjoint packets reserve a larger power for one bridge between successive packets. Use smaller powers inside each packet and still smaller ones for the suppressed steps, with the powers for large pairs smallest. This is feasible because every prescription uses one power per actual large slot, counting a split pair power only once. The largest separating bridge orders two packets, including their exterior marks. Thus packets in one convention combine in that convention. Extra pairs between packets or at the ends can be inserted as in the lemma. More explicitly a comparison from such a pair to a packet keeps a separating power, unless the pair is on the near side of that power. In that case it keeps an internal packet contribution or a remaining smaller bridge. Terminal offsets within the packet cannot cancel any exterior bridge. This also justifies using a single packet without any others.

Use $Y$ first and $X$ last unless specified otherwise. In the preceding convention send the source $-1$ to $X/2-1$, and in the following convention to zero. In both cases take the two cuts $N,X-1$. All fixed steps are distinct in magnitude apart from units and the pieces deliberately split within a pair. The split estimate of Theorem~\ref{thm:gaps457} gives distinct indices and avoidance of the omissions outside the explicitly checked local steps. The adjacent assignments and Lemma~\ref{lem:holes429} complete both signs as in Theorem~\ref{thm:one464}.

\begin{lemma}[A single initial four]\label{lem:first466}
Suppose the first four has unit $\sigma$. Allow arbitrary pairs before it. After it allow any disjoint packets which fill preceding gaps for $\sigma=+1$ or following gaps for $\sigma=-1$, with extra ordinary pairs. For every mixed word there is a common placement. In fact only $\sigma=1$ with no positive after the first free letter can be left undecided.
\end{lemma}
\begin{proof}
Let $A,B=A+P,C=B+\sigma,D=C+Q$ denote the first four. If some free term of sign $\sigma$ has decreasing rank at least three, take such a term for $P$ and the largest free magnitude with its sign for $Q$. If there are pairs before $A$, use the second largest magnitude in the last bridge before $A$. Put the other powers into their slots as above. All groups after $D$ are within $|Q|/8$ of it, including their marks. The earlier pairs are separated from $A,B,C$ by the second largest magnitude. In particular $A,B,C$ are consecutive among the long indices in numerical order, in one direction or the other. For $\sigma=1$ the odd sources $A,D-1$ take terminals $A-1,B$. These four marks fill the preceding gaps of the four. Reflection gives the following version when $\sigma=-1$. The packets near $D$ simply continue this convention on either side of $D$, while any earlier pairs can be inserted in the resulting gaps. The terminal distances for the two sources are one and $|Q|$.

If the second free sign is $\sigma$ and no later one is, take $P$ of rank two and $Q$ of rank one. All other free signs are $-\sigma$. For $\sigma=1$ all earlier pairs lie just above $A$ within $|P|/8$, and all later packets lie just below $D$ within $|P|/8$. The four alone has the same preceding marks as above. Insert the earlier pairs in $[A,B)$ with following marks and the later groups below $D$ with preceding marks, since $D-1$ is above them. The case $\sigma=-1$ reverses these local inequalities and the two conventions by reflection about $A$.

The remaining mixed possibility is $\sigma=-1$ with only the first free sign negative. Start with a free positive, put $P=Y$ and take the negative for $Q$. All other large steps are positive. Then $A<D<C<B$. Use the row with terminals $X/2-1,B-1,D-1$ from Theorem~\ref{thm:seven460}. The earlier pairs lie below $A$ and can be inserted there. The later packets lie strictly between $D$ and $C$ above the mark $D$, so they take following gaps. If $\sigma=-1$ and all free signs are positive, again start with a free positive, put $P=Y$ and take the largest free term for $Q$, using a smaller term at the start. Use the row $Y-1,B-1,D-1$. The earlier pairs lie below $A$ and the later packets above $D$, with the mark $D$ below them. This exhausts the cases.
\end{proof}

\begin{theorem}[Correctionwise equality]\label{thm:center466}
For arbitrary gaps and $t\ge2$ the common and negative leading counts agree separately at each correction in
\[
 {\cal S}_{p,u}+
 \begin{cases}
 \{0\}&t\ \text{even},\\
 \{-1,1\}&t\ \text{odd}.
 \end{cases}
\]
For even $t$ the full $2^m$ words occur at every indicated correction.
\end{theorem}
\begin{proof}
Pair successive fours with opposite units by Lemma~\ref{lem:packet466}, leaving the first four single when $t$ is odd. Prescribe the remaining pair corrections by the sumset. For even $t$ use preceding gaps throughout. For odd $t$ apply Lemma~\ref{lem:first466} to mixed words and Lemma~\ref{lem:move464} to the others.
\end{proof}

\begin{theorem}[Separated fours]\label{thm:separated466}
Suppose $t\ge2$ and some maximum matching leaves at least one bounded pair between successive fours in spine order and at least one further bounded pair, so $u\ge t$. There is no restriction on the other gaps. Then
\[
 C=C_-=\frac{(2R+1)2^m-E}{s!},\qquad 0\le E\le4 .
\]
Only the two words with zero or one initial positive and all remaining signs negative, at corrections $R-1,R$, need be tested. In other words $E$ is the number of rejections among these four negative tests of Theorem~\ref{thm:rec464}.
\end{theorem}
\begin{proof}
For $|\delta|\le R-2$ pair the first two fours with opposite units. Give the remaining $t-2$ fours the same sign $\sigma$. Match each of these with a preceding bounded pair in the intervening space, using the second row of Lemma~\ref{lem:packet466} or its reflection. The $u-t+2\ge2$ remaining bounded pairs and $p$ large pairs fill the full interval of radius $p+2(u-t+2)$. The $t-2$ designated bounded pairs contribute $-2(t-2),-2(t-2)+4,\ldots,2(t-2)$. Thus the resulting intervals overlap, giving the interval of radius $p+2u$ about $\sigma(t-2)$. Taking both signs covers $[-R+2,R-2]$ with all words.

For $\delta=\sigma R$ or $\sigma(R-1)$ leave the first four single and use one preceding bounded pair for each of the remaining fours. Give every four unit $\sigma$, every large pair correction $\sigma$ and every bounded pair correction $2\sigma$, lowering one undesignated bounded contribution to $\sigma$ if needed. Lemma~\ref{lem:first466} covers all but the four listed possibilities. Each admitted remaining word transfers by Lemma~\ref{lem:move464}.
\end{proof}

\begin{theorem}[Uniform comparison over all gaps]\label{thm:uniform466}
For every $t\ge24$, put $k=\lfloor t/8\rfloor$, $e=p+u+\sum_{j=0}^r g_{2j}$ and $U=K2^m/s!$. Then
\[
 0\le 1-\frac{C}{C_-}\le1-\frac C U\le
 \begin{cases}
 2\exp(-e/162)&e\ge k,\\
 2\exp(-k/54)&e< k .
 \end{cases}
\]
In particular the relative deficit tends to zero exponentially in $t$, uniformly over the fixed gap vectors. This comparison concerns the leading coefficients after taking the counting limit for each chain.
\end{theorem}
\begin{proof}
Use signs in \emph{increasing} magnitude order for this proof. Assign the smallest $p$ free powers to the large pairs. There remain $3t-1+e$ independent letters under the uniform count of words. For any correction in $\mathcal D$ prescribe the pair corrections and the multiset of four units realizing it, using the sumset calculation of Theorem~\ref{thm:one464}. The units can be permuted among the fours.

\paragraph{Ordinary slots.}
Start with $Y$ and finish with $X$. For a four of unit $+1$ select a positive step for $P$, and for unit $-1$ a negative step for $Q$. Give it larger neighbors on both sides, ignoring the central unit. This means the other step of the four and the adjacent exterior step on the selected side. Lemma~\ref{lem:rank438} gives the four preceding marks. Indeed between the two clusters joined by the selected step no other long index can intervene, by dominance of the neighboring steps. This remains true for an exterior segment with several steps. The large pairs have smaller width than every adjacent bridge, and use preceding marks as well. The terminal of $-1$ fills the last gap.

For $n$ ordinary fours and $L$ available slots, select ranks $i_1<\cdots<i_n$. For ranks $i_j$ through $i_n$ there are $L-i_j-(n-j)$ larger unselected terms. Thus
\[
 i_j\le L-3n+3j-2
\]
suffices to fill the neighbors successively from largest selection down, since at most $2(n-j+1)$ positions are needed. If the largest selection has one neighbor already supplied above the whole list, increase the right side by one for every $j$. Coincident neighbor positions reduce the demand. The selected positions do not neighbor each other.

\paragraph{Many extra slots.}
If $e\ge k$, take $L=3t-1+e$ and $n=t$. Require each sign to occur at least $4h/9$ times in every prefix of length $h\ge e$. At $h=e+3j-3$ this gives at least $j$ of either sign since $e\ge3$. Thus for any prescribed unit counts a fresh letter of the desired sign can be taken at each stage. The rank criterion applies.

\paragraph{Few extra slots.}
If $e=0$ use Theorem~\ref{thm:exp438}. Otherwise $1\le e<k$. Break the list of fours into runs at joins containing an intervening pair or more than one bridge step. There are at most $e+1$ runs. We can take $k$ disjoint adjacent doubles of fours in at most $e$ stretches, each stretch strictly inside one run, with an ordinary four on each side. Keep all runs if there are at most $e$. If there are $e+1$ runs, discard one of minimum length. In either case at most $e$ runs remain and their total length is at least $te/(e+1)$. A retained run of length $h$ allows up to $\max(0,\lfloor(h-2)/2\rfloor)$ consecutive doubles, a capacity of at least $(h-3)/2$. Thus the total capacity is at least
\[
 \frac{te}{2(e+1)}-\frac{3e}{2}.
\]
Since $t\ge8k$ and $k\ge3$, this is at least $2k-3/2\ge k$ for $e=1$, and at least $8k/3-3(k-1)/2\ge k$ for $2\le e<k$. Denote the number of chosen stretches by $v\le e$.

Let $\sigma$ be a majority unit sign. Use the two-four rule in the proof of Theorem~\ref{thm:exp438} for these $k$ doubles with both units $\sigma$. In increasing magnitude order it takes two $-\sigma$ terms, two $\sigma$ terms and one arbitrary term. Require each sign in every prefix of length $h\ge3k$ to occur between $4h/9$ and $5h/9$ times. Take the first $2k$ opposite letters, all within $6k$. Take $2k$ majority letters between ranks $6k+1$ and $12k$, possible by subtracting the prefix bounds. Use ranks $15k+1$ through $16k$ for the arbitrary letters. Use the largest $k+v$ powers as the $k-v$ joins within stretches and the $2v$ exterior joins. The reserves are disjoint since $3t-1+e\ge24k-1+e$. Every double is numerically uninterrupted: to reach another group one crosses an exterior join or a join between doubles larger than all internal steps.

There remain $n=t-2k$ ordinary fours and $L=3n-1+e-v$ slots. One neighbor of the largest selection can be supplied by a reserved join, since each stretch has ordinary fours on both sides. Put a positive largest selection immediately after the stretch, or a negative one immediately before it. Hence it suffices to use ranks $i_j\le3j-2$.

We verify this last selection. Write $h=3j-2$. Until the first $2k$ opposite letters are deleted, the surviving prefix consists entirely of majority letters. After those deletions its original length is at least $3k$ since the first $3k$ positions contain fewer than $2k$ opposite letters. If $f$ additional letters have been deleted in this prefix, the surviving majority count is at least
\[
 4(h+2k+f)/9-f.
\]
This lower bound is at least $j=(h+2)/3$ exactly when
\[
 h+8k-5f\ge6.
\]
For $f=0$ this is immediate. If $0<f\le2k$, the prefix reaches beyond rank $6k$, with at least $4k$ survivors from the first $6k$ ranks. If $2k<f\le3k$, it reaches beyond rank $15k$, with at least $11k$ survivors from the first $15k$ ranks. Thus $h\ge4k$ and $h\ge11k$, respectively, giving a left side of at least $2k\ge6$ in both cases. The opposite count is at least $j-2k$: for $j>2k$ use $4h/9-2k\ge j-2k$ if $f\le2k$ since those additional deletions were majority letters. For $f>2k$ use $4(h+2k+f)/9-3k\ge j-2k$. The final largest reserve is outside the prefixes under consideration.

Thus all-majority selection works, and greedy selection of opposite letters whenever possible needs at most $2k$ majority letters. All intermediate counts occur by replacing selected ranks by smaller unused ranks one at a time until reaching the first $n$ ranks, preserving every rank bound. The required majority count is between $t/2-2k$ and $n$, hence at least $2k$. This proves the construction.

Finally, for independent fair signs the probability of failure of the prefix condition from length $h_0$ onward is at most $2\exp(-h_0/162)$ by the stopped exponential argument in Theorem~\ref{thm:exp438}. Use $h_0=e$ or $3k$ respectively. Each passing word realizes every correction, giving the stated bounds.
\end{proof}

The comparison does not imply exact equality for fixed parameters.

\subsection{Further corrections from prescribed group positions}

Throughout this subsection assume $t\ge2$. Keep the fixed maximum matching and number its fours in spine order. Put $b_i=1$ if the space immediately before four $i$ contains a bounded pair, and $b_i=0$ otherwise. For the first four use the initial space. The following test uses only these bits and the pair counts.

\begin{theorem}[An interval from a tiling]\label{thm:tile468}
Choose $a\in\{0,1\}$ and leave the first $a$ fours single. Tile the remaining list by adjacent doubles and singletons, allowing a singleton at $i$ only if $b_i=1$. Let $b$ count these singletons, excluding the initial $a$. For each $\sigma=\pm1$ the leading counts agree at every correction in
\[
 \sigma(a+b)+b\{-2,2\}+{\cal S}_{p,u-b}.
\]
Here the operations on sets are Minkowski sums. For $a=0$ every word occurs there. If $u-b\ge2$, or $u-b=1$ and $p\ge1$, the union over both signs is the full integer interval of radius $p+2u+a+b$.
\end{theorem}
\begin{proof}
Attach to each singleton its last preceding bounded pair in the specified space. These packets are disjoint from each other and from the doubles, including all steps between the two members of each double. A double contributes zero. By Lemma~\ref{lem:packet466} each attached pair contributes either signed two independently, with four unit $\sigma$, using preceding gaps for positive $\sigma$ and following gaps otherwise. Insert all unassigned pairs by the same lemma and its combination rule. With no initial single this works for every word. Otherwise Lemma~\ref{lem:first466} handles every mixed word, and Lemma~\ref{lem:move464} transfers each accepted nonmixed word.

Under the additional hypotheses the free pair sum is an integer interval of radius $p+2(u-b)$, by adding two bounded summands or one bounded and one large summand first. Its radius is at least two, so the translates at spacing four leave no hole. This gives radius $p+2u$ about each of $\pm(a+b)$. They overlap since $a+b\le1+u\le p+2u$.
\end{proof}

For each $a$ initialize $D_{a-1}=\varnothing$, $D_a=\{0\}$. For $i>a$ set
\[
 D_i=D_{i-2}\ \cup\
 \begin{cases}1+D_{i-1}&b_i=1,\\ \varnothing&b_i=0.\end{cases}
\]
Removing the last tile shows that $D_t$ gives exactly the attainable $b$. 
\paragraph{Greedy parity characterization.}
Fix $a$ and scan positions $a+1,\ldots,t$ from left to right. Start with $L=0$. At position $i$, increase $L$ by one exactly when $b_i=1$ and $i\equiv a+L+1\pmod 2$. Thus the first selected position has parity $a+1$, and the required parity alternates thereafter. At the end of the scan,
\[
 \boxed{D_t=\{b\in\mathbb Z:0\le b\le L,\quad b\equiv t-a\pmod 2\}.}
\]
Indeed, eligible singleton positions $a<q_1<\cdots<q_b\le t$ give a tiling precisely when all intervening runs, including the two ends, have even length. With $q_0=a$ and $q_{b+1}=t+1$, this says that each difference $q_{j+1}-q_j$ is odd. Equivalently $q_j\equiv a+j\pmod 2$ for $1\le j\le b$ and $b\equiv t-a\pmod 2$. This includes $b=0$, when the entire suffix must have even length.

For any such list, the greedy scan selects its $j$th position no later than $q_j$. This holds for the first choice by minimality. Inductively, after the preceding choice, $q_j$ is still ahead and has the required parity. Thus $b\le L$. Conversely, the first $b$ greedy choices satisfy the position conditions, and the final parity condition makes the remaining suffix even. This proves the formula, giving a linear-time computation of the attainable counts.

Consider all pairs $(a,b)$ with $a\in\{0,1\}$ and $b\in D_t$ for that $a$ which satisfy the interval hypotheses of Theorem~\ref{thm:tile468}. If this family is nonempty, let $B$ be the maximum of $a+b$ over it. Since $u>0$ in that case, the ambient interval has radius $R=p+2u+t$. The certified interval has radius $p+2u+B$, leaving at most $2(t-B)$ corrections undecided. If the family is empty, the individual sumsets still apply without an interval conclusion. For example, take even $t\ge4$, $p=1$, $u=2$ and a bounded pair immediately before the second four. Leave the first four single and double the suffix after the second. This adds two corrections at each end of the interval of Theorem~\ref{thm:center466}, even though $u<t$.

\begin{lemma}[Equal units in the local test]\label{lem:equal468}
In the preceding convention take two fours of unit $+1$. Read the five assigned signs $w_1,\ldots,w_5$ in \emph{increasing} magnitude. The search of Lemma~\ref{lem:packet466} with this fixed unit order succeeds exactly when
\[
 \begin{split}
 &w_1=+1\quad\text{and at least one of }w_2,w_3,w_4\text{ is positive},\\
 &\text{or}\quad (w_1,w_2)=(-1,+1)\quad\text{and}\quad w_3\ne w_4 .
 \end{split}
\]
Negating the input signs gives the test for two negative units in the following convention.
\end{lemma}
\begin{proof}
The finite check \texttt{anc/binary468/check.py} tries all 32 words with the same permutations, offsets, forbidden connector and three paddings as in Lemma~\ref{lem:packet466}. The first alternative gives 14 words and the second gives four. The program independently checks the successful witnesses by comparing doubled coefficient vectors in decreasing order of magnitude and tests the available terminal gaps by Hall's criterion. A separate enumeration in \texttt{anc/binary469/independent.py} checks all $32\cdot120=3840$ word and permutation pairs, including the failed cases. In 3057 cases the sources repeat a gap or occupy the forbidden exterior gap. Of the remaining cases, 80 violate Hall's condition for the vacant gaps and 703 admit complete assignments. In particular, for each of $--++-$ and $--+++$, 108 permutations fail the source test and the other 12 fail the matching test. For each of the other twelve rejected words every permutation fails the source test.

Neither the dominance argument nor the insertion of smaller intervening steps in that lemma uses opposition of the two units. Reflection gives the other convention. Failure here concerns only the prescribed finite search.
\end{proof}

\begin{theorem}[A test for the outer corrections]\label{thm:outer468}
Take $t=2d$ with $d\ge1$ and either sign $\sigma$. Of the free magnitudes reserve the largest $d-1$ and take the next $5d$. Partition the latter into $d$ sets of five in any way. Let $j$ sets pass Lemma~\ref{lem:equal468} after multiplying their signs by $\sigma$. Then the given word has common placements for all corrections in
\[
 \bigcup_{i=0}^j (2i\sigma+{\cal S}_{p,u}).
\]
In particular $j=d$ reaches $\sigma R$, irrespective of the gaps.
\end{theorem}
\begin{proof}
Put $G=\sum_{j=0}^r g_{2j}$. After reserving $Y$ and $X$ at the ends, the fours use $2t$ internal powers and the large pairs use $p$. The $t+p+u$ groups require $t+p+u-1$ joins, with $G$ further steps in the even segments. Hence
\[
 m=2t+p+(t+p+u-1)+G=6d-1+2p+u+G.
\]
Pair consecutive fours. The $5d$ assigned powers include one connector within each packet. The $d-1$ reserved powers supply one bridge between each two successive packets. This leaves exactly $2p+u+G$ powers, of which $p$ go to the large pairs and $p+u+G$ to the remaining steps. Choose $i$ passing sets for equal units and use opposite units on the rest. Assign one set to each packet. All remaining powers are smaller, so one can give the smallest to the large pairs and distribute the others among the unused steps. Lemmas~\ref{lem:packet466} and~\ref{lem:equal468} now combine in a single convention. The endpoints use $Y,X$ and the initial terminal prescribed for that convention. This proves the assertion.
\end{proof}

For example, repeat $(-,+,-,+,-)$ in increasing magnitude on the five-element sets. Every set passes for $\sigma=1$ despite the negative majority. The tests above are sufficient. They do not decide whether every remaining mixed word admitted by the negative test transfers to the common test.

\subsection{Necessary prefix bounds with arbitrary gaps}

We continue with the notation of Theorem~\ref{thm:budget464}. All statements about leading negative keys use separated representatives outside the lower-order exceptions there. A mark here is an odd zero-gap pair of long branches, not a terminal assignment. Write $M$ for an edge of the negative pairing and $S$ for an even spine segment in the auxiliary path. Use the nearest pairing of Theorem~\ref{thm:seven431}.

\begin{lemma}[Crossings forced by tight jumps]\label{lem:cross470}
Fix the scan in Theorem~\ref{thm:budget464}. Write $a$ for its number of one-edge jumps and $b$ for the number of $M$ edges removed by longer jumps. Set $A_0=u-a$, $B_0=b-t$ and $\Delta=R-|\delta|$. Then
\[
 0\le B_0\le A_0,\qquad A_0+B_0\le\Delta .
\]
There are at least $t-B_0$ disjoint blocks of the following form, allowing reversal. In auxiliary path order they read
\[
 A\ \mathop{-}^{M}\ U\ \mathop{-}^{S}\ B\ \mathop{-}^{M}\ V,
\]
with marks $AB,UV$ and $S$ of cost one. In the shortened list the block $A,B,V$ can be expanded in order $A,B,U,V$ with steps $P,e,Q$, where $P,Q$ are its two signed large powers and $e=\pm1$ is its surviving matching correction.
\end{lemma}
\begin{proof}
We have $a\le u$, $b\ge t$ and $|\delta|\le r-b+a$ by Theorem~\ref{thm:budget464}. A longer jump of cost $h$ removes at most $h-1$ matching edges, by alternation, and charges exactly $h-1$ selected marks. Thus $b\le\alpha-a=t+A_0$.

Let $J$ count the longer jumps. Each contains at most one interior vertex belonging to an unselected mark, and every unselected mark has at least one endpoint hidden in this way. At most $J-t$ of the $t$ unselected marks have both endpoints hidden. Among jumps hiding one such vertex, a jump removing just one $M$ must have length two and cost two. Indeed if the cost exceeds the length, tight charging needs every interior vertex to be a first endpoint of a selected mark. At equal cost the only other possibility is $S,M,S$. Both end vertices are selected, so neither interior vertex can be selected, by independence across a unit $S$. This contradicts the required second charge. At most $b-J$ jumps remove more than one $M$. Hence at least $t-(J-t)-(b-J)=t-B_0$ unselected marks have a retained endpoint and a hidden endpoint in a two-edge jump of cost two.

Orient one such jump as $A,U,B$ with edges $M,S$ and let $V$ be the retained mate of $U$ in the unselected mark. If $V$ is on the $A$ side, the route from $B$ through $U$ to $V$ costs two. Since $AB$ already costs one, the shortened segment from $A$ to $V$ costs at most one, or a further shortcut saves a power. Neither endpoint can be incident to a zero-cost jump. Indeed, $A$ already belongs to the selected mark $AB$, and $V$ belongs to the unselected mark $UV$. If the segment had at least two edges, its first and last edges would be distinct and each would cost at least one. Thus the segment is a single edge of cost one. It cannot be another selected shortcut, and the matching edge of $A$ is inside the jump. It must therefore be an $S$ edge. But $AV$ and $UB$ would then give two spine joins between the same two distinct odd pairs, impossible on the original spine. On the $B$ side use the route from $A$ through $U$ to $V$ instead. Now $B$ and $V$ are likewise unavailable for zero-cost jumps. The same cost argument forces a single edge $BV$, necessarily $M$ since $UB$ uses the spine edge at $B$. The resulting blocks are disjoint since the selected jump endpoints and the two endpoints of their respective unselected marks are disjoint.

Write $B-A=P$ and $V-B=Q+e$. The alternative route via $U$ has one matching step and one dyadic step. Both powers must be large and separated, since otherwise that route loses a logarithmic degree. Uniqueness of the two signed digits and reduction modulo eight force the same two powers and correction $e$. The possibility $U-A=Q+e$ would make $U-B=Q-P+e$ odd of magnitude greater than one, contradicting the unit-cost spine step. Thus $U=B+e$. Reversal negates and reverses the steps as required.
\end{proof}

\begin{theorem}[A necessary sign test for arbitrary gaps]\label{thm:prefix470}
Let $\delta\ne0$. In decreasing magnitude order write a one for each free sign agreeing with $\delta$ and a zero otherwise. Let $q$ be the number of ones and put
\[
 h=\max\{0,|\delta|-p-4u-1-3\min(u,\lfloor(R-|\delta|)/2\rfloor)\},
 \qquad d=q-h .
\]
For every leading negative key $d\ge0$, and every prefix has excess of ones over zeros at most
\[
 2d+2\mathbf 1_{\delta<0}.
\]
In particular at $\delta=\pm R$ one needs at least $\max(0,t-2u-1)$ agreeing signs. For $u=0$ the threshold is $\max(0,|\delta|-p-1)$ throughout.
\end{theorem}
\begin{proof}
The assertions for $h=0$ are automatic. Read the shortened path from zero to $N$ for positive correction and backwards for negative correction. All signs and corrections are measured in this orientation. Let $k$ count long vertices hidden by the longer jumps. Expand $g$ disjoint blocks obtained in Lemma~\ref{lem:cross470}, where $g\ge t-B_0$. There are $k-g$ still hidden long vertices. The $b$ removed matching edges had $2b$ endpoints, of which $k$ were hidden before expansion. Each block uses one of their retained endpoints and restores one hidden endpoint. There remain $2b-k-g$ retained endpoints of removed matches outside the blocks. The surviving large matches outside the blocks number $n=r-a-b-g$. Counting the long vertices other than zero gives
\[
 2r=4g+2n+2a+(2b-k-g)+(k-g).
\]
The first three terms count the expanded blocks, the remaining large matches and the bounded jumps. The last two count the remaining retained and hidden vertices, respectively.

\paragraph{Symbols.}
Use relative positions with branch index $x$ at $2x$. An arrow $R$ or $L$ at this index records a neutral at $2x+1$ or $2x-1$, respectively. Ignore both endpoints zero and $N$. Retain the following symbols in path order.
\begin{enumerate}
\item A block with positive unit gives $R0L$, with the middle two adjacent indices treated as one cluster. A negative unit gives $L0R$. Indeed the mixed matching edges $AU,BV$ force the omissions $A+e,V-e$ since the alternative indices $U-e,B+e$ are occupied. The nearest pairing puts the odd relative neutrals on the indicated sides.
\item Each remaining large match with correction $+1$ gives $R0$ or $0L$, and one with correction $-1$ gives $L0$ or $0R$. In fact a mixed pair with displacement $Z+e$ has its omission one step $e$ from the first parent or one step $-e$ from the second. The other distance is dyadic. Separation fixes the unit sign, and the nearest pairing in a double omission has the same convention.
\item Use one unmarked symbol $0$ for each of the $a$ bounded jumps, treating its endpoints as one cluster. Use a single $0$ for each of the $2b-k-g$ other retained endpoints just counted.
\end{enumerate}
All distinct symbols are separated by at least one large step, including across an expanded block boundary. Indeed bounded jumps are disjoint and the only restored units are internal to the middle clusters. The zero branch, which is unmatched, cannot be part of a displayed block or a bounded jump.

\paragraph{Numerical conflicts.}
Let $C_0=(k-g)+(a+b-g)$. We show that at most $C_0$ joins read $RL$ in increasing numerical order.

\emph{Hidden vertices.} The open intervals of distinct $RL$ joins are disjoint. Hence at most $k-g$ such intervals contain a hidden long vertex.

\emph{Even terminals.} Consider any remaining join at indices $x<y$. Both arrows are singletons from mixed pairs. Since there is no hidden long branch strictly between them, each of the $y-x-1$ interior even relative positions would be a short branch or a neutral, except possibly for an even relative terminal. Such a terminal can occur only in a single omission with both adjacent odd relative positions neutral, by the run analysis of Lemma~\ref{lem:odd427}. Its two parents would be long branches at distance two, paired to each other. Here the only possible parents are $x,y$, already in mixed pairs. If $y=x+1$ the arrows coincide, which is impossible. Otherwise, unless some interior even position sends its terminal edge to an even relative terminal, all $y-x-1$ interior even positions require adjacent odd terminals, but two of the $y-x$ odd positions are occupied by the arrows. Hence each such conflict requires a distinct even relative terminal, possibly outside this interval. There are at most $a+b-g$ of these in the whole order. Indeed each comes from a distinct matching edge of separation two, hence from a bounded jump or a removed matching edge outside the expanded blocks. The surviving large matches and both matches of each expanded block have large separation. The interior sources in distinct intervals are distinct and cannot share a terminal. This proves the second allowance $a+b-g$ and hence the bound $C_0$.

\emph{Example.} The following small configuration illustrates why an even terminal outside the interval must be considered. In relative positions the spine runs through $0,2,6,8,16,14,18$ and then to the virtual endpoint $20$. The columns give the arm assignments.
\[
\begin{array}{c|rrrrrrr}
 \text{parent}&0&2&6&8&18&16&14\\
 \text{neutral}&-1&3&5&9&10&12&13\\
 \text{terminal}&1&19&7&17&11&4&15
\end{array}
\]
All edge distances are dyadic. The arrows at positions $8$ and $14$ point inward, yet the interior neutral at $12$ reaches the even terminal at $4$. This is an example of the local incidence rule, without a separation assumption.

\paragraph{Score before sorting.}
Let $f$ count negative block units and $w$ negative corrections on the $n$ remaining large matches. Pad the symbol word on the left with $L$ and on the right with $R$, and let $\mathcal P$ count the resulting $LR$ joins. The blocks alone give at least $g+1-2f$, also for the empty list. Inserting $R0$ or $0L$ cannot decrease the count, since a broken $LR$ is replaced at one end. Each other insertion costs at most one. Thus
\[
 \mathcal P\ge g+1-2f-w-a-(2b-k-g).
\]
Subtracting two for the padding and $C_0$ for the numerical conflicts gives
\[
 \mathcal P-2-C_0\ge 4g-3b-1-2f-w-2a=:H_* .
\]
Here the retained and hidden losses sum to $(2b-k-g)+(k-g)=2b-2g$, and the even terminals contribute at most $a+b-g$. Since
\[
 |\delta|\le g-2f+n-2w+2a=r-b+a-2f-2w ,
\]
we obtain
\[
\begin{aligned}
 H_*&\ge |\delta|-r-3a-2b+4g-1\\
 &\ge |\delta|-p-4u-1+3A_0-6B_0\\
 &\ge |\delta|-p-4u-1-3\min(u,\lfloor\Delta/2\rfloor).
\end{aligned}
\]
Here $\Delta=R-|\delta|$. Thus $H_*\ge h$ in the nontrivial case.

\paragraph{Prefix cuts.}
Compress each segment between successive symbols to its largest power for ordering purposes. In any comparison of two clusters the largest intervening term determines their order. The two exterior segments each have a positive leader in the original direction by the strict interior bounds. Delete these two leaders and omit the other nondominant segment terms. The interior signs left in decreasing magnitude form a subsequence of the full list after deleting two originally positive terms.

For clarity, cut at the $\ell$ largest interior leaders. Let $P_0$ count positive oriented leaders still uncut. Write $B'$ for the unpadded $LR$ count and $U'=2-[\text{starts in }R]-[\text{ends in }L]$. Let $H'$ count cuts at $LR$. Arrange the pieces in numerical order, reversing each internally for now. This gives $B'-H'$ internal $RL$ joins. The piece starts in $R$ and ends in $L$ together number at least $2H'+2-U'$. At most two can be exposed and each external join can absorb one without conflict. Thus at least $\max(0,2H'-\ell-U')$ further conflicts occur. Recursively sorting the reversed pieces costs at most $P_0$ adjacent segment interchanges, one per positive uncut leader, by splitting at the largest remaining step. Each removes at most one conflict by Lemma~\ref{lem:swap441} with an unmarked closing symbol. Subtracting the final allowance $C_0$ gives
\[
 P_0\ge H_*+\max(U'-H',H'-\ell)\ge h-\lfloor\ell/2\rfloor .
\]

Taking no cuts gives $q\ge h$. For any prefix of length $l$ of the full interior list after the two exterior deletions, cut at the retained leaders in it. Then $\ell\le l$ and all uncut positive leaders lie in its suffix. Thus the suffix contains at least $h-\lfloor l/2\rfloor$ ones, giving prefix excess at most $2d$. For positive correction this list is obtained by prepending two ones to the free word and deleting two ones, which cannot reduce any prefix count. For negative correction prepend two zeros and delete two zeros. Each free prefix then maps to a prefix whose excess is smaller by at most two. This proves the test.
\end{proof}

For example, let $p=u=0$, $t\ge3$ and $\delta=t$. A free word beginning with a minus followed by a single plus and then only minuses is mixed and is excluded for every choice of the even gaps compatible with these parameters. The prefix test is not sufficient. For $t=2$, $p=u=0$, $g_8=1$ and all other gaps zero, the word $-+----$ at correction two passes with $h=q=1$ but is excluded by Theorem~\ref{thm:nine462}. A proof of unrestricted equality still requires transferring or excluding the remaining mixed keys.

\paragraph{Independent verification.}
The directory \texttt{anc/binary471} contains three checks. The programs \texttt{paths.cpp} and \texttt{geometry.py} make finite checks of the crossing count and local incidences, including the displayed example. The arithmetic loop in \texttt{closure.py} also tests a finite parameter range.

The separate sorting check in \texttt{closure.py} applies at every word length. Record the first and last symbols in path order and in numerical order, giving at most $3^4=81$ states. For each state maximize
\[
 2(B'-F-P_0)-\ell ,
\]
where $F$ counts numerical $RL$ joins before padding. A leaf has weight zero. On merging two children, add their weights, add two for a new path $LR$ and subtract two for a new numerical $RL$. Use the opposite child order numerically for a negative join. Subtract two for an uncut positive join, zero for an uncut negative join, or one for a cut of either sign.

First close the table under uncut merges, then close the resulting table under cut merges. This covers every hierarchy obtained by cutting the largest leaders, since no cut lies below an uncut join. Both tables stabilize under all permitted merges. Induction on the tree therefore bounds every realization by its stored weight. Adding twice the number of $LR$ joins introduced by padding and subtracting four gives maximum zero. Thus $P_0\ge\mathcal P-2-F-\lfloor\ell/2\rfloor$, independently verifying the sorting inequality. This calculation assumes the symbol representation and does not verify the geometric hypotheses for arbitrary lengths.

\subsection{Saturated prefixes and transfer from the final segment}

A key is called common if it passes the common test of Theorem~\ref{thm:rec464}. Continue to use $h,q,d$ from Theorem~\ref{thm:prefix470}, with $d$ denoting the surplus here. The initial positive run of the full signed list includes the two leading powers.

\begin{lemma}[Moving a step before the final join]\label{lem:move472}
Suppose a leading negative placement uses a power from the initial positive run anywhere in the final segment of $1+g_0$ steps to the virtual endpoint. Then its key is common.
\end{lemma}
\begin{proof}
The segment from the virtual endpoint to branch 1 survives the scan of Theorem~\ref{thm:budget464}, since the virtual endpoint is unmarked. All its steps are therefore signed powers of the key. Read toward the virtual endpoint. Replace the indicated positive step $P$ by a new sufficiently separated power $X'>4N$, and translate the destination of that step and every later fixed index, including the virtual endpoint, by $D=X'-P$. The new total is $N'=N+D$. Moving the chosen term to the front preserves the signed word and the correction.

Only short branches occur strictly beyond that step before the virtual endpoint. Their translated indices lie in $[N,N')$, are distinct and avoid all old fixed indices and omissions. In the old interval retain the assignments at every position, using the vacated short indices for the variable prefix. Put short branches at every new index in $[N,N')$, including the translated fixed ones. In relative coordinates the new negative assignments are $2j\mapsto2j+1$. For the positive sign use
\[
 2j\longmapsto
 \begin{cases}
 2j+1&N\le j<X'-1,\\
 -2&j=X'-1,\\
 2j-1&X'\le j<N'.
 \end{cases}
\]
Indeed $N'=X'+(N-P)$ with $N-P\ge0$, since the original positive step stayed in $[0,N]$. These assignments exhaust the added targets and give the alternation of Lemma~\ref{lem:move464}. They depend only on the short index, irrespective of its position in the spine traversal. The translated part retains its internal steps and its first join is the new power. 

Let $E$ be the set of old indices of the short branches translated in this operation, excluding the virtual endpoint. Let $W$ be the old set available for the variable traversal after deleting the omissions and all fixed indices except the entry point. That entry point is unchanged. The new available set is the disjoint union
\[
 W'=W\ \dot\cup\ E\ \dot\cup\
 \bigl(([N,N')\cap\mathbb Z)\setminus(E+D)\bigr).
\]
Thus $|W'|-|W|=|E|+(D-|E|)=D$, exactly the increase in the variable prefix length. The number of deleted indices remains fixed. Lemma~\ref{lem:holes429} gives the same short traversal for both signs, and constancy on separated representatives gives the claim.
\end{proof}

\begin{theorem}[Parity at the prefix boundary]\label{thm:parity472}
For arbitrary gaps and $\delta\ne0$, if $d$ is odd, a leading negative key cannot start its free word with $2d+2\mathbf1_{\delta<0}$ signs agreeing with $\delta$.
\end{theorem}
\begin{proof}
For $h=0$ the proposed run exceeds $q$. Otherwise use the full interior word of Theorem~\ref{thm:prefix470}, after deleting the two exterior leaders but before discarding nondominant terms. It contains $q$ ones. Suppose a prefix of even length $k$ has excess $2d$. Its suffix contains exactly $h-k/2$ ones. Let $\ell$ count the leaders in this prefix. With the notation of that theorem, the $P_0$ uncut positive leaders all lie in the suffix, so
\[
\begin{aligned}
 h-k/2 &\ge P_0\ge H_*+\max(U'-H',H'-\ell)\\
       &\ge h-\lfloor\ell/2\rfloor\ge h-k/2 .
\end{aligned}
\]
All inequalities are equalities. Since $k$ is even and $\ell\le k$, we have $\ell=k$. In particular
\[
 U'=0,\qquad H'=k/2 .
\]
Indeed both $U'-H'$ and $H'-k$ must be at most $-k/2$. Write $B'$ for the unpadded $LR$ count and $C_0$ for the numerical conflict allowance. Equality also forces $\mathcal P-2-C_0=H_*=h$. Since $\mathcal P=B'+2-U'$, the initially reversed pieces already have
\[
 B'-H'=h+C_0-k/2=P_0+C_0
\]
internal conflicts. Each of the at most $P_0$ interchanges removes at most one conflict, and at most $C_0$ conflicts remain after sorting. Hence no additional conflict can occur at a join of the initially reversed pieces.

Call a left end marked if it starts with $L$ and a right end marked if it ends with $R$. At each cut the indicators for an $L$ just before it and an $R$ just after it are equal. Otherwise there would be more than $k+2$ marked ends of the reversed pieces, exceeding the capacity of the joins and the two exposed ends. Denote the common indicator by $z_i$, and set $z_0=z_{k+1}=1$. Both exposed ends are marked and each join carries exactly one mark. Piece $i$ in path order, internally reversed, starts with indicator $z_i$ and ends with indicator $z_{i-1}$.

For $\delta>0$, the indicated initial run would give a prefix of $k=2d$ ones in the interior word. This argument also works whenever the \emph{interior} word starts with $2d$ ones. The cuts are all positive in the chosen orientation, so the pieces occur in path order. We get $z_0=z_1=z_k=z_{k+1}=1$ and $z_{i-1}+z_{i+1}=1$ for $1\le i\le k$. The period $1100$ forces $4\mid k$, a contradiction.

For $\delta<0$ the initial $2d+2$ free ones must retain both prepended zeros ahead of them, since otherwise the interior excess exceeds $2d$. We have a saturated prefix of length $k=2d+4$. Its two largest leaders are negative in the chosen orientation, and all others positive. The exterior leaders are smaller than every cut. The path runs from $N$ to zero, so the first and last cuts in path order must be negative. Otherwise dominance puts a cluster above $N$ or below zero. Hence the numerical order is $k+1,2,3,\ldots,k,1$. As in Theorem~\ref{thm:prefix442}, the joins give
\[
 z_k+z_2=z_{k-1}+z_1=1,\qquad
 z_{i-1}+z_{i+1}=1\quad(2\le i\le k-1).
\]
Each parity subsequence alternates cyclically and has length $d+2$, again impossible for odd $d$.
\end{proof}

\begin{theorem}[Transfer at small positive surplus]\label{thm:transfer472}
Let $\delta>0$ and let $l$ be the length of the initial positive run of the free word, in decreasing magnitude. For a leading negative key put $d=q-h$ as before. Then
\[
 l\le 2d-\mathbf1_{d\ {\rm odd}}.
\]
At equality both exterior leaders of Theorem~\ref{thm:prefix470} belong to the initial positive run of the full signed list, and the key is common. In particular every accepted negative key with $q=h$ transfers for arbitrary gaps, including mixed words.
\end{theorem}
\begin{proof}
Theorem~\ref{thm:prefix470} gives $l\le2d$, and Theorem~\ref{thm:parity472} excludes equality with $2d$ when $d$ is odd. Thus the stated bound holds.

Suppose it is attained. For $h=0$ we have $d=q$ and $l\le q$, so either $q=0$ or $q=1$ with its only positive first. All positive powers then lie in the full initial run, including both exterior leaders. Lemma~\ref{lem:move464} gives the transfer.

For $h>0$ both exterior leaders are positive. If either lay outside the full initial positive run, deleting them would remove at most one of its $l+2$ letters. The interior word would then begin with at least $l+1$ ones. For even $d$ this exceeds the interior bound $2d$ of Theorem~\ref{thm:prefix470}. For odd $d$ it reaches the forbidden interior run of length $2d$ in the proof of Theorem~\ref{thm:parity472}. Thus both leaders lie in the run.

Branch 1 survives as the first long vertex from $N$ and cannot be the zero branch since that would leave cycles. It belongs to the first retained symbol seen from $N$. Hence the exterior leader at $N$ is the largest magnitude in the final segment of Lemma~\ref{lem:move472}, which gives the transfer. Finally $q=h$ implies $d=0$, so the bound forces $l=0$ and equality holds.
\end{proof}

For example, if $p=u=0$, $t\ge3$ and $\delta=t$, every negative key with exactly $t-1$ free positives transfers, wherever its signs occur. Fewer positives are impossible. This does not assert that every word with $t-1$ positives is accepted.

\begin{theorem}[A reduced negative test for chains of fours]\label{thm:reduce472}
Suppose $p=u=0$ and $t\ge2$. There is an exact test for leading negative keys using at most $4t+2$ retained large powers, independently of the gap lengths. One must also check that the discarded letters fit the prescribed segments.
\end{theorem}
\begin{proof}
Here $r=2t$ and $A_0=B_0=0$. Lemma~\ref{lem:cross470} supplies $t$ disjoint blocks, using all $4t$ marked vertices. The unmatched zero branch is therefore branch $4t+1$. Within each block the two marks are joined by a unit-cost spine segment. Thus the blocks pair consecutive marks and cover the entire list. The first mark must pair with the second, and induction fixes the remaining pairs. Expanding each crossing recovers the original spine order, since both marks and the middle spine edge are actual spine edges. Consequently the blocks have steps $P,e,Q$ with units summing to $\delta$. The $t+1$ exterior and intervening segments have lengths $1+g_{4j}$ for $0\le j\le t$, read in reverse index order toward $N$.

Try the choices of units and assignments of distinct ranks to the $2t$ outer steps of the fours and to the largest one or two terms of each segment, retaining two whenever its length exceeds one. In the two exterior segments require a positive largest term. Each remaining slot of a segment must take a discarded term smaller than its second largest. Number ranks from largest to smallest magnitude. Sort the unused ranks as $x_1<\cdots<x_m$ and the second-rank thresholds as $b_1\le\cdots\le b_m$, repeating a segment's threshold once per remaining slot. Here $m$ locally denotes the number of discarded terms. A filling exists exactly when
\[
 x_i>b_i\qquad(1\le i\le m).
\]
Indeed, if two ranks are assigned in inverted order, the smaller rank already exceeds the larger threshold, so exchanging them preserves both strict inequalities. Removing all inversions gives the sorted assignment. Conversely the displayed inequalities give a filling directly. Reject the current choice if any inequality fails. There are at most $2t+2(t+1)$ retained powers.

Use the retained list with all unused terms suppressed. Starting at zero, compute the long indices and total. Require the nonzero long indices strictly inside the endpoints. For each four $A,B,C,D$ in path order use omissions $A+e,D-e$ and odd indices $\min(A,A+e),\min(D,D-e)$. These are forced as in Theorem~\ref{thm:prefix470}. With cuts at the long indices including zero and the final total, require distinct half-open gaps for the odd indices. Match those indices together with $-1$ bijectively to the vacant gaps by dyadic distance, as in Proposition~\ref{prop:terminal439}.

For justification, any difference between a source and a gap endpoint, including the unit adjustment for the exclusive endpoint, is a signed sum of distinct powers and a bounded constant. Each segment occurs in full or is absent. For a source $v$ outside a vacant gap $[l,r)$, the possible integer distances form the closed interval
\[
 \begin{cases}
 [l-v,r-1-v],& v<l,\\
 [v-r+1,v-l],& v\ge r .
 \end{cases}
\]
An incidence exists exactly when this interval contains a power of two. In particular a hit only at the excluded endpoint $r$ does not suffice. The largest two terms of each difference survive, whenever present. Thus the sign and the comparisons with adjacent powers of two are unchanged, by the distance-interval argument of Theorem~\ref{thm:nine462}. This remains true for a single power or a constant since then nothing in the difference is discarded. The source $-1$ is to the left of all gaps, and other sources are outside the vacant gaps. Hence every incidence is preserved in both directions.

Restore any matching of discarded terms. Place the initial leader first and the final leader last. Interior segment points remain strictly inside by dominance applied from both ends, and a nonempty partial segment retains a large term in comparisons with any long index or omission. Thus no new coincidences occur. Distinct clusters are separated, and the only unit steps are internal to the fours. The matched gaps give the terminal assignments by adjacency, and the bounded-deletion traversal completes the negative placement. Conversely any leading negative witness yields a retained list passing all these tests.
\end{proof}

\paragraph{Independent checks.}
The program \texttt{anc/binary473/incidence.py} reconstructs the full and reduced paths, compares their cut orders and source gaps, and checks each vacant-gap incidence by enumerating dyadic offsets. It uses a separate subset calculation for the terminal matching and tests the sorted rank criterion against the nested Hall inequalities. These finite comparisons supplement the proof. The bound $4t+2$ concerns retained powers, not the cost of searching the original ranks.

The reduced test concerns the negative order. Failure of a particular common construction does not imply that the negative test fails.

\section{Further spider obstructions}\label{nav:sec:general-spider-obstructions}
The equal-leg classification in Section~\ref{nav:sec:spiders} does not exhaust nonstar spider obstructions. The parity and degree conditions distinguish very different families of spiders.

\begin{definition}[General spiders and one-subdivided stars]\label{def:general-spider}
For $k\ge2$ and positive integers $\ell_1,\ldots,\ell_k$, let $S(\ell_1,\ldots,\ell_k)$ be the tree formed by identifying one endpoint of each of $k$ paths of the indicated lengths. Their common vertex is called the center. For $n\ge4$, write $S_n^{\mathrm{sub}}=S(2,1,\ldots,1)$ with $n-2$ legs, exactly one of length two. It is obtained by subdividing one edge of the star on $n-1$ vertices, and has order $n$ and center degree $n-2$.
\end{definition}

\begin{lemma}[Independence and uniqueness for spiders]\label{lem:general-spider-parity}
Let $G=S(\ell_1,\ldots,\ell_k)$ and let $o$ be the number of odd legs. Denote its bipartition by $(X,Y)$ with the center in $X$. Then
\[
 |X|-|Y|=1-o,\qquad
 \alpha(G)=\max(|X|,|Y|).
\]
The maximum independent set is unique exactly when all legs are even or all are odd. In the all-even case it is $X$; in the all-odd case it is $Y$. In particular, in an all-even spider of odd order $n$, every coprime labeling on an even-start interval assigns the even labels exactly to $X$.
\end{lemma}
\begin{proof}
Along leg $i$, excluding the center, the two bipartition classes have $\lfloor\ell_i/2\rfloor$ and $\lceil\ell_i/2\rceil$ vertices respectively. The largest independent set containing the center has size $1+\sum_i\lfloor\ell_i/2\rfloor$; without the center the size is $\sum_i\lceil\ell_i/2\rceil$. These are $|X|,|Y|$ and their difference is $1-o$. A path of odd order has a unique maximum independent set and a path of positive even order has more than one. For $o=0$, including the center is strictly optimal and each residual leg has odd order after the first vertex is excluded, so the maximum is unique. For $o=1$ both center choices attain the maximum, and for $o\ge2$ the center is excluded. In that last case, uniqueness occurs exactly when every leg has odd order. Finally in the all-even case $|X|=(n+1)/2$, and the even labels of an even-start interval form a maximum independent set of that size, necessarily $X$.
\end{proof}

\begin{theorem}[Prime-cover maximum-degree obstruction]\label{thm:prime-cover-degree}
If a graph $G$ of order $n\ge2$ is uniformly prime and $n\le Y(x)$, where $Y(x)$ is the prime-covering function of Definition~\ref{def:prime-cover}, then
\[
       \Delta(G)\le n-\left\lfloor n/x\right\rfloor.
\]
Consequently for a positive absolute constant $c$ and all sufficiently large $n$,
\[
       \Delta(G)\le n-c\frac{\log n\,\log\log\log n}{\log\log n}.
\]
\end{theorem}
\begin{proof}
Take an interval of length $n$ covered by one residue class for each prime at most $x$, as in Proposition~\ref{prop:prime-cover-chromatic}. Each label in this translated interval has a divisor $p\le x$. Its residue class of multiples of $p$ contains at least $\lfloor n/p\rfloor$ labels, including itself. It is nonadjacent in the coprimality graph to each other label in that class. Its degree is thus at most $n-\lfloor n/p\rfloor\le n-\lfloor n/x\rfloor$. The same bound holds in any spanning subgraph. For the asymptotic assertion choose $x=\lceil Cn\log\log n/(\log n\log\log\log n)\rceil$, as in the proof of Theorem~\ref{thm:asymptotic-clique-obstruction}; the prime-covering theorem ensures $Y(x)\ge n$ for large $n$, while $\lfloor n/x\rfloor\gg\log n\log\log\log n/\log\log n$.
\end{proof}

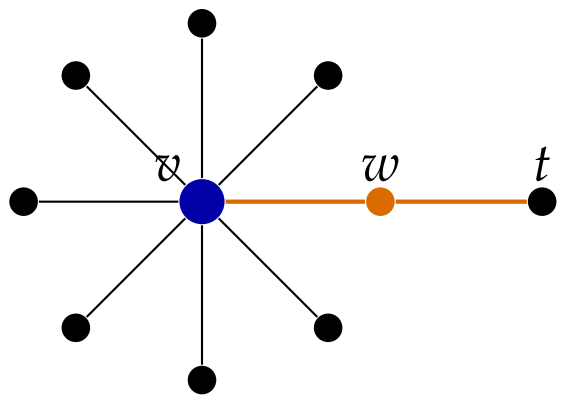
\begin{figure}[!htbp]
\centering
\begin{tikzpicture}[font=\small,leaf/.style={circle,fill=black,inner sep=1.9pt},center/.style={circle,fill=blue!65!black,inner sep=3pt}]
\node[center] (c) at (0,0) {};
\node[above left] at (c) {$v$};
\foreach \i in {0,...,6}{
\node[leaf] (u\i) at ({1.18*cos(45+45*\i)},{1.18*sin(45+45*\i)}) {};
\draw (c)--(u\i);
}
\node[leaf,fill=orange!85!black] (w) at (1.18,0) {};
\node[leaf] (t) at (2.25,0) {};
\draw[orange!85!black,thick] (c)--(w)--(t);
\node[above] at (w) {$w$};
\node[above] at (t) {$t$};
\node[below] at (0,-1.54) {$n-3$ leaves directly at $v$; one length-two leg};
\end{tikzpicture}
\caption[The one-subdivided star]{A schematic illustration of $S_n^{\mathrm{sub}}$. Unlike a length-two spider, it has $n-3$ legs of length one. The center has degree $n-2$.}
\label{fig:subdivided-star}
\end{figure}

The arithmetic antecedent of the following finite maximum-degree obstructions is the study of near relative primes in consecutive sequences by Kuo and Fu~\cite{KuoFu2010}.

\begin{theorem}[Explicit nonstar spider obstructions]\label{thm:subdivided-star-counterexamples}
The graphs $S_{48}^{\mathrm{sub}}$ and $S_{49}^{\mathrm{sub}}$ are not uniformly prime.
\end{theorem}
\begin{proof}
Impose $a\equiv-r\pmod p$ for the following primes and offsets:
\[
\begin{array}{c|rrrrrrrrrrrrr}
 p&2&3&5&7&11&13&17&19&23&29&31&37&41\\\hline
 r&0&0&2&1&2&5&2&6&0&11&11&4&0
\end{array}
\]
By the Chinese remainder theorem one may take $a=275194188183858$. Each even offset in the interval of length $48$ has at least two other even offsets. For the odd offsets, counted from one in steps of two, the numbers of noncoprime neighbors are
\[
 (6,15,3,9,15,2,4,20,9,2,15,2,2,22,6,3,15,4,9,15,2,6,15,9).
\]
These counts follow by taking the greatest common divisor of each pair of labels; the supplementary verifier \texttt{verify\_subdivided\_stars.py} reproduces them. Appending offset $48$ preserves the counts as lower bounds and adds an even label with many noncoprime neighbors. Thus every label in each interval has at least two noncoprime neighbors, and the coprimality graph has maximum degree at most $n-3$. This is incompatible with the center degree $n-2$.
\end{proof}

\section{Partially subdivided stars and near relative primes}\label{sec:partial-stars}
The star theorem of Zhang and Li~\cite[Theorem~2.9]{tree:ZhangLi2026} gives the threshold $16$. Questions 2 and 3 in Section~4 of that article concern nonstar obstructions and diameter thresholds. We relate both questions to coprimality in the interval $I_{k,n}=\{k,\ldots,k+n-1\}$. In this section subscripts indicate leg multiplicities, whereas the arguments of $S(\ell_1,\ldots,\ell_k)$ in Definition~\ref{def:general-spider} indicate individual lengths.

\begin{definition}[Partially subdivided stars]\label{ps:def}
Write $\mathsf{S}_{m,r}$ for the spider with $m$ legs of length one and $r$ legs of length two, allowing paths as degenerate spiders. Thus $\mathsf S_{n-3,1}=S_n^{\mathrm{sub}}$ for $n\ge4$, and $\mathsf S_{0,r}=T_r$ for $r\ge1$. It has order $n=1+m+2r$. It is obtained from $K_{1,m+r}$ by subdividing $r$ distinct edges once each.
\end{definition}
Every such tree is $1$-prime: put $1$ at the hub and use consecutive pairs on the long legs. Requiring every starting integer changes the answer considerably.

\begin{theorem}[Partial subdivisions of stars]\label{ps:th:main}
For $m\ge1$ the following table gives all uniformly prime trees $\mathsf{S}_{m,r}$ with $0\le r\le3$. Only orders $n\ge 2r+2$ are considered in each row.
\[
\begin{array}{cl}
\toprule
r & \text{Orders giving uniform primality}\\
\midrule
0 & n\le16\\
1 & n\le40\ \text{or}\ 42\le n\le46\\
2 & n\le90\\
3 & n\le156\\
\bottomrule
\end{array}
\]
In addition, every $\mathsf{S}_{m,r}$ with $m\ge1$, $r\ge2$ and $n\le90$ is uniformly prime. The same holds for $m\ge1$, $r\ge3$ and $n\le156$. For $m=0$ and $r\ge1$, uniform primality holds exactly when $r\le9$.
\end{theorem}

In particular, adding a short leg can restore uniform primality: $\mathsf{S}_{38,1}$ fails whereas $\mathsf{S}_{39,1}$ succeeds. At the same order $41$, replacing two short legs by one long leg also restores uniform primality. In contrast, subdividing every edge imposes a parity constraint that is absent from our construction with at least one short leg.

Call two distinct interval members \emph{partners} if their greatest common divisor exceeds one. Kuo and Fu~\cite[p.~123]{KuoFu2010} require exactly $r$ partners. We use the cumulative convention and call a member with \emph{at most} $r$ partners an $r$-near relative prime. Let $\mathcal U_r$ consist of the positive lengths $n$ for which every $I_{k,n}$ has such a member. The interval theorem underlying our results is as follows.
\begin{theorem}[Near relative primes]\label{ps:th:interval}
With $[a,b]$ denoting an integer interval,
\[
 \mathcal U_0=[1,16],\qquad
 \mathcal U_1=[1,40]\cup[42,46],\qquad
 \mathcal U_2=[1,90],\qquad \mathcal U_3=[1,156].
\]
\end{theorem}

The first equality is the classical result of Pillai and Brauer~\cite{tree:Pillai1940,tree:Brauer1941}. Kuo and Fu~\cite[pp.~124--125]{KuoFu2010} reported examples at lengths $41$ and $115$ for one and two allowed partners, respectively, and proved eventual failure for one allowed partner in arithmetic progressions of any fixed positive difference. Sun~\cite{SunTrees2026} pointed out an error in the printed starting value at length $41$ and gave a valid obstruction for the one-subdivided star. Indeed, the third member of the printed interval satisfies $\gcd(249606071933,40!)=1$ and hence has no partner. We include independent residue checks throughout. The first failure for one allowed partner precedes permanent failure by six orders. For both two and three allowed partners, the first failure is permanent.

The case with no short legs recovers Theorem~\ref{tree:thm:classification}. We give a second proof using the same arithmetic construction as for the partial subdivisions. Theorem~\ref{ps:th:main} extends the two explicit examples in Theorem~\ref{thm:subdivided-star-counterexamples} to a complete classification for one, two and three subdivided edges.

\subsection{From interval members to hubs}\label{ps:sec:graphs}
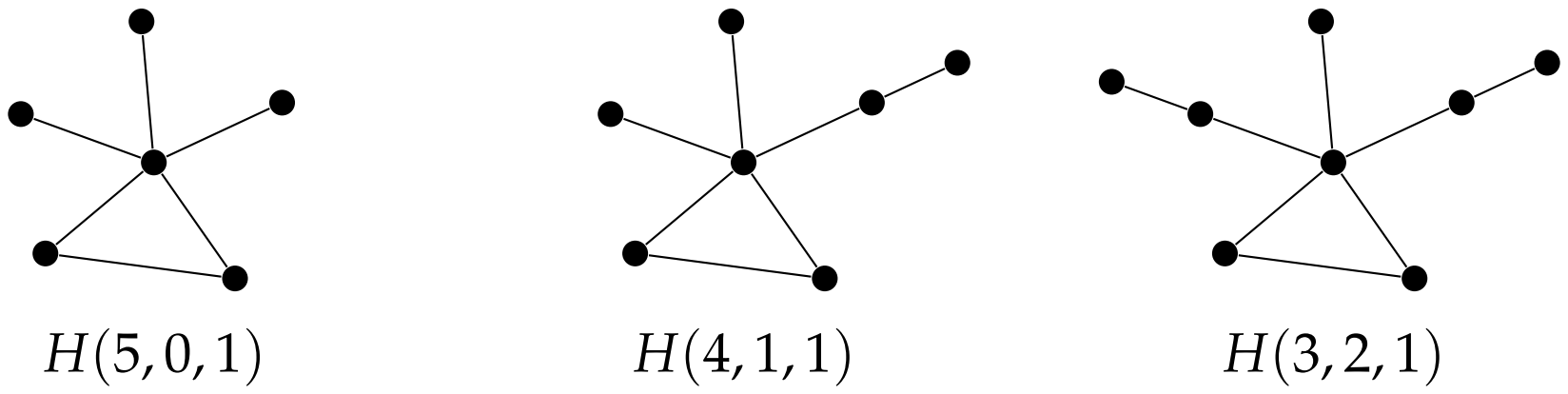
\begin{figure}[ht]
\centering
\begin{tikzpicture}[scale=.82,vertex/.style={circle,fill=black,inner sep=1.8pt}]
\foreach \x/\t in {0/0,5/1,10/2}{
\begin{scope}[xshift=\x cm]
\node[vertex] (c) at (0,0) {};
\foreach \a in {25,95,160,220,305}{
\node[vertex] (v\a) at (\a:1.2) {};
\draw (c)--(v\a);}
\draw (v220)--(v305);
\ifnum\t>0 \node[vertex] (u) at (25:2.0) {};\draw (v25)--(u);\fi
\ifnum\t>1 \node[vertex] (w) at (160:2.0) {};\draw (v160)--(w);\fi
\pgfmathtruncatemacro{\m}{5-\t}
\node at (0,-1.65) {$H(\m,\t,1)$};
\end{scope}}
\end{tikzpicture}
\caption{One triangle and zero, one or two long legs. Removing the edge opposite the hub in each triangle recovers the corresponding spider.}\label{ps:fig:hub}
\end{figure}

For $m\ge1$, $r\ge0$ and $0\le j\le\lfloor(m-1)/2\rfloor$, let $H(m,r,j)$ be obtained from $\mathsf{S}_{m,r}$ by adding a matching of size $j$ among the $m$ short leaves. Thus $j$ triangles meet at the hub and at least one short leaf remains. The hub has degree $n-1-r$. Figure~\ref{ps:fig:hub} illustrates this construction.

\subsubsection{Pairing the labels on each side of the hub}
Fix an odd label $x$. A run on either side of $x$ consists of the labels $x+\varepsilon i$ for $1\le i\le L$, where $\varepsilon=1$ or $-1$. Mark position $i$ if $\gcd(x,i)>1$. These are precisely the partners of $x$ in the run. We seek disjoint coprime pairs covering all marked positions with no pair containing two marks.

\begin{lemma}\label{ps:lem:repair}
If the entire interval has length at least twelve and $x$ has at most four partners in it, the labels in either run can be partitioned into $\lfloor L/2\rfloor$ coprime pairs and, for odd $L$, the singleton at position one, with at most one mark in each pair.
\end{lemma}
\begin{proof}
For even $L$ pair $(1,2),(3,4),\ldots$; for odd $L$ set aside position one and pair $(2,3),(4,5),\ldots$. Suppose a pair contains two marks. Let $e$ be its even position and $o$ its odd position. Distinct odd primes $p,q$ dividing $x$ divide $e,o$, respectively, since $|e-o|=1$.

We first show that $e=2p$ and $o=q$. If $e\ge4p$, the four positions $p,2p,3p,4p$ are marked, and $o$ is a fifth since $p\nmid o$. Thus $e=2p$. If $o\ge3q$, the marks $q,2q,o$ are distinct from $p,2p$ since $q\nmid 2p$. This again gives five marks. The odd multiple $o$ of $q$ must therefore be $q$.

Moreover, $2p$ is the only even mark in the run. A further even multiple of $p$ would force the four multiples just considered as well as $q$. An even multiple of $q$ would imply $L\ge2q\ge4p-2\ge3p$, giving the five distinct marks $p,2p,3p,q,2q$. Finally a further even mark divisible by another odd prime $u\mid x$ would force $u,2u$ in addition to $p,2p,q$.

\emph{Even run.} Here $q=2p-1$. Replace the pairs on $[1,2p]$ by
\[
 (1,2p),\quad (2,3),(4,5),\ldots,(2p-2,2p-1).
\]
The first pair has label difference $q$, and its first label is congruent to $\varepsilon$ modulo $q$. Thus the two labels are coprime. Position one is unmarked.

\emph{Odd run.} Here $q=2p+1$. Keep the singleton at one. Pair $p+1$ with $2p+1$ and pair consecutively on each of $[2,p]$ and $[p+2,2p]$. These intervals have even length. The exceptional pair has difference $p$, and the label at $p+1$ is congruent to $\varepsilon$ modulo $p$. Its even position $p+1$ is unmarked. It remains to check $2p-1$, now paired with $2p$. If it were marked, it would be prime: a proper prime divisor $u$ shared with $x$ would give another even mark $2u<2p$. Thus $2p-1$ and $2p+1$ would both be prime. For a prime $p>3$ one of these numbers is a multiple of three exceeding three. Hence $p=3$, giving marks $3,5,6,7$. The run has length at most eight since position nine would be marked, and the opposite run has length at most two since its third position would also be marked. This contradicts $n\ge12$.

In both cases all unchanged pairs and all newly formed consecutive pairs other than the one involving $2p$ have unmarked even position. This completes the construction.
\end{proof}

\begin{theorem}\label{ps:lem:hub}
For $m\ge1$, $0\le r\le4$ and $0\le2j\le m-1$, the graph $H(m,r,j)$ admits a labeling on $I_{k,n}$ exactly when the interval contains an $r$-near relative prime.
\end{theorem}
\begin{proof}
Necessity follows from the hub degree. Choose a label $x$ with at most $r$ partners. For $n\ge12$ any such label is odd, since every even label has at least five partners. For $n\le11$ choose a label with no partners by the ordinary star result, proved independently in Subsection~\ref{ps:sec:finite}. In this case ordinary consecutive pairing on either side of $x$, leaving the closest position unused on an odd run, suffices even if $x$ is even.

Apply the run pairing on both sides of $x$. If $n$ is even there is one singleton; if $n$ is odd there are at most two and $m$ is even. Hence we obtain at least
\[
 r+\left\lfloor\frac{m-1}{2}\right\rfloor
\]
pairs. Choose $r$ pairs including every pair with a partner, placing any partner at the terminal vertex of a long leg. Choose $j$ further pairs for the triangles. All unused labels go on short leaves. Placing $x$ at the hub gives the desired labeling.
\end{proof}

\begin{corollary}\label{ps:cor:conversion}
For $0\le r\le4$ and $m\ge1$, the graph $H(m,r,j)$ is uniformly prime exactly when $n\in\mathcal U_r$. More generally, if $m\ge1$, $r\ge s$, $0\le s\le4$ and $n\in\mathcal U_s$, then $\mathsf{S}_{m,r}$ is uniformly prime.
\end{corollary}
\begin{proof}
Start with $H(m+2r-2s,s,r-s)$ and remove one hub edge from each triangle. The resulting spanning tree is $\mathsf{S}_{m,r}$. Removing edges preserves every valid labeling.
\end{proof}

\subsubsection{When all legs have length two}
For odd $n=2r+1$ call a starting value $k$ \emph{blocking} if every even offset $i$ has an odd offset $j$ with $\gcd(k+i,k+j)>1$. Write $\mathcal B$ for the set of odd orders admitting a blocking start.
\begin{proposition}\label{ps:prop:block}
For $r\ge1$, $\mathsf{S}_{0,r}$ is uniformly prime if and only if $2r+1\notin\mathcal B$.
\end{proposition}
\begin{proof}
In the absence of a block choose an even offset $i$ whose label is coprime to every odd-offset label. Put it at the hub. Both residual runs have even length. Use consecutive pairs with the odd offset adjacent to the hub.

Conversely, all common prime factors between opposite offsets are odd, since their difference is odd. A blocking start can therefore be made even by adding the product of the odd primes below $n$ if necessary. The $r+1$ even labels must occupy an independent set. The only independent set of size $r+1$ consists of the hub and the terminal vertices: omitting the hub permits at most one vertex per leg, and including it excludes every intermediate vertex. The hub must therefore have an even offset and be adjacent to every odd-offset label, contrary to blocking.
\end{proof}

\begin{theorem}\label{ps:th:block}
For odd $n\ge3$, one has $n\in\mathcal B$ precisely when $n\ge21$.
\end{theorem}

\subsection{A common construction for large orders}\label{ps:sec:construction}
Write $C_t(n)$, for $2\le t\le6$, for the existence of an interval in which every label has at least $t$ partners. Thus $C_t(n)$ is equivalent to $n\notin\mathcal U_{t-1}$. For odd $n$ let $C_1(n)$ denote $n\in\mathcal B$. This last test concerns only even offsets and requires an odd-offset partner.

Use coordinates $i$ in any block of $n$ consecutive integers. Selecting residue $r_p$ for prime $p$ means imposing $z\equiv-r_p\pmod p$ on the translation $i\mapsto z+i$. The Chinese remainder theorem realizes any finite collection of such choices, one per prime, with $z$ as large as desired. All members of each selected class are multiples of $p$. Conversely only primes below $n$ can divide a difference of two distinct labels.

\begin{lemma}[Ordered capacities]\label{ps:lem:greedy}
Suppose each of $d$ requests can be served by any one unused prime at most its capacity. Write the capacities in increasing order $h_1\le\cdots\le h_d$ and the available primes as $q_1<\cdots<q_v$. All requests can be served by distinct primes exactly when $v\ge d$ and $q_j\le h_j$ for $1\le j\le d$.
\end{lemma}
\begin{proof}
The first $j$ requests require $j$ primes at most $h_j$. Conversely assign $q_j$ to request $j$.
\end{proof}

\begin{theorem}[Signed powers of two]\label{ps:th:cover}
Let $n\ge21$, $t\in\{1,2,3\}$, with $n$ odd when $t=1$. Put $a=\lfloor(n-1)/3\rfloor$, decreasing $a$ by one if $t=1$ and $a$ is odd. Put $b=n-1-a$ and
\[
 E=\{i\in[-a,b]: |i|=2^j,\ j\ge1\}
 \ \cup\ \{i\in[-a,b]: i>2a,\ i\text{ even}\}.
\]
For each $i\in E$ make $t$ requests of capacity $h(i)=\max(a+i,b-i)$. If these requests can be served by distinct primes greater than $a$, then $C_t(n)$ holds.
\end{theorem}
\begin{proof}
Use the block $[-a,b]$. Select the zero class of every odd prime $p\le a$. Since $b\ge2a$, each such class contains $-p,0,p,2p$. In particular zero has three partners. Every nonzero even coordinate of absolute value at most $2a$ that is not a signed power of two has an odd prime divisor at most $a$, so it also has at least three partners. Each even coordinate in such a class has an odd partner, for instance $p$.

For an exceptional coordinate $i$ and each prime $q$ serving it, select $i\bmod q$. At least one of $i-q,i+q$ lies in the block by the capacity condition. These odd partners are distinct for distinct assigned primes. Thus every even coordinate has the required partners. For $t=1$, $a$ is even, so even coordinates correspond to even offsets. For $t=2,3$, select the odd class modulo two; the odd coordinates then receive even labels and have at least three partners each.
\end{proof}

\begin{corollary}\label{ps:cor:large}
The tests $C_1,C_2,C_3$ hold on their respective domains for $n\ge10000$.
\end{corollary}
\begin{proof}
We have $b\le2a+5$, so at most two extra even coordinates occur beyond $2a$. There are at most $6\log_2 n+6$ requests, all of capacity at least $\lfloor n/2\rfloor$. Using the bounds $x/(\log x-1/2)<\pi(x)$ for $x\ge67$ and $\pi(x)<1.25506x/\log x$ for $x>1$ from Rosser and Schoenfeld~\cite[(3.3), (3.6)]{tree:RosserSchoenfeld1962}, and noting $\log(n/2)-1/2<\log(n/3)$, we obtain
\[
 \pi(n/2)-\pi(a)\ge\pi(n/2)-\pi(n/3)
 >\left(\frac12-\frac{1.25506}{3}\right)\frac{n}{\log(n/3)}
 >\frac{0.081n}{\log n}.
\]
At $10000$ the last expression exceeds $87$ whereas $6\log_2 n+6<86$. The ratio of these two expressions is increasing thereafter, since both $n/\log n$ and $n/(\log n)^2$ increase for $n>e^2$. This supplies the required distinct primes.
\end{proof}

\subsubsection{Four partners per label}
A shorter negative side of the coordinate block allows us to retain five multiples of each small odd prime. This leaves a second group of exceptions in addition to the powers of two.

\begin{theorem}\label{ps:th:four}
Let $n\ge157$, $a=\lfloor(n-1)/4\rfloor$, $b=n-1-a$, and $B=\lfloor b/2\rfloor$. On $[-a,b]$ make the following requests:
\begin{enumerate}
\item four at each signed power of two of absolute value at least two, with capacity $\max(a+i,b-i)$ at position $i$;
\item two at $2q$ for each prime $a<q\le B$, with capacity $a+2q$.
\end{enumerate}
If the ordered capacities admit distinct primes greater than $B$, then $C_4(n)$ holds.
\end{theorem}
\begin{proof}
Select the odd coordinates modulo two and the zero class for all odd primes at most $B$. Odd coordinates receive even labels. For $p\le a$ an odd prime, the five positions $-p,0,p,2p,3p$ lie in the block. Every nonzero even coordinate other than a signed power of two has an odd prime divisor $q\le B$. If $q>a$, its absolute value must be $2q$ since $4q>3a+3\ge b$, and only the positive sign is possible. At $2q$ the zero class already supplies partners $0$ and $q$. For each request select the class of its position modulo the assigned prime. The resulting new partner is at the assigned prime distance. At $2q$ neither previous partner has this distance, since the previous distances are $q$ and $2q$. All four partners are therefore distinct.
\end{proof}

\begin{lemma}\label{ps:lem:split}
Write $A=4(\lfloor\log_2 a\rfloor+\lfloor\log_2 b\rfloor)$ and $J=\pi(B)$. The following inequalities suffice for the capacity condition in Theorem~\ref{ps:th:four}:
\begin{align}
 A+J &\le\pi(2a),\label{ps:c1}\\
 A+J+2\pi(31a/25)&\le\pi(3a)+2\pi(a),\label{ps:c2}\\
 A+3J&\le\pi(87a/25)+2\pi(a).\label{ps:c3}
\end{align}
They hold for $a\ge250000$.
\end{lemma}
\begin{proof}
Serve the power requests first, then those with $q\le31a/25$, then the remaining ones, always using the smallest unused prime greater than $B$. The respective capacities are at least $2a,3a,87a/25$. The cumulative counts give \eqref{ps:c1}--\eqref{ps:c3}.

Let $N=4a\ge10^6$ and $X=N/\log N$. For $c=3/8$ and $31/100$ the upper estimate of Rosser and Schoenfeld~\cite[(3.2)]{tree:RosserSchoenfeld1962} gives
\[
 \frac{\pi(cN)}{cX}<
 \frac{\log N}{\log(cN)}\left(1+\frac{1.5}{\log(cN)}\right).
\]
Both factors decrease with $N$. Evaluation at $10^6$ gives upper bounds $1.203$ and $1.223$, respectively. Since $B\le3N/8+3/2$, we have $J\le 1.203(3/8)X+2$. Also $A+6\le8\log_2 N+6<0.004X$, by evaluation at $10^6$ and monotonicity of $N/(\log N)^2$ and $N/\log N$. Using $\pi(cN)>cX$ for $c=1/4,1/2,3/4,87/100$, it suffices to check
\[
\begin{aligned}
0.004+0.375(1.203)&<0.50,\\
0.004+0.375(1.203)+0.62(1.223)&<1.25,\\
0.004+1.125(1.203)&<1.37.
\end{aligned}
\]
All three inequalities hold.
\end{proof}

\subsection{Finite verification}\label{ps:sec:finite}
We give the search criterion in detail because failure to find a covering must certify an assertion for every starting integer. The positive witnesses in the other direction need no search to verify.

\subsubsection{Exhausting the small orders}
For the full interval test with target $1\le t\le6$ we ask whether every label can have at least $t$ partners. Here target one refers to failure of the ordinary star condition. The separate cross-parity test $C_1(n)$ requires one odd-offset partner for each even offset.

For the full test take $n\ge 2(t+1)$ and fix either parity for the offsets receiving even labels. These labels have at least $t$ partners from the prime two alone. The \emph{active} offsets are the remaining ones. In the cross-parity test the active offsets are precisely the even offsets, and the prime two plays no role. In either case all active offsets have the same parity.

\begin{lemma}\label{ps:lem:credits}
For each odd prime $p<n$ choose a residue class in $[0,n-1]$, and for every active offset $i$ in that class give it $s-1$ credits, where $s$ is the size of the class. For the full test an active offset meets its target $1\le t\le6$ exactly when its total credit is at least $t$. For the cross-parity test one credit is necessary and sufficient.
\end{lemma}
\begin{proof}
Choose a positive start $k$ satisfying $k\equiv-r_p\pmod p$ for every selected residue $r_p$ and, in the full test, the prescribed parity modulo two. The Chinese remainder theorem permits this choice because the moduli are distinct primes. Thus the selected class for $p$ consists of exactly the offsets whose labels are divisible by $p$.

In the full test the active label $k+i$ is odd. Each partner $k+j$ contributes one credit for each common prime divisor. All these primes are odd and smaller than $n$, since they divide $|i-j|$. Consequently the credit count is at least the number of partners, with equality unless some partner is counted twice or more.

Suppose two distinct primes $p<q$ divide both labels. Then $|i-j|\ge pq$. Moving from $i$ toward $j$, consider the offsets at distances
\[
 p,\quad 2p,\quad 3p,\quad 4p,\quad 5p,\quad q.
\]
All six lie in the interval since $q\ge5$, and they are distinct because $p\nmid q$. The first five give partners through $p$ and the last through $q$. Thus overcounting occurs only when the active label already has at least six distinct partners. This proves the equivalence for every stated target.

For the cross-parity test, a credit at $i$ means that its selected class contains another offset. In the direction of that offset the first step of length $p$ stays in the interval and reverses parity. Conversely, an opposite-parity partner shares an odd prime divisor with $k+i$, giving a credit.
\end{proof}

\begin{proposition}\label{ps:prop:search}
Enumerate the classes of odd primes $p<n/2$. At a completed choice let $c_i$ be the credits at an active offset $i$. Make $(t-c_i)_+=\max(0,t-c_i)$ requests of capacity $\max(i,n-1-i)$. This choice extends to a covering exactly when Lemma~\ref{ps:lem:greedy} succeeds with primes $n/2\le p<n$.
\end{proposition}
\begin{proof}
Each remaining class has at most two members, and a pair has opposite parities. Hence each prime supplies at most one credit to one active offset. It can do so precisely when the prime does not exceed that offset's capacity. All assignments can be made simultaneously by the Chinese remainder theorem. Apply Lemma~\ref{ps:lem:credits}.
\end{proof}

For pruning, let $D=\sum_i(t-c_i)_+$ be the outstanding demand. For any unused odd prime put $m_p=\lceil n/p\rceil$. Its class contains at most $\lceil m_p/2\rceil$ active offsets because parities alternate. It can reduce $D$ by at most
\[
  \left\lceil m_p/2\right\rceil\min(t,m_p-1).
\]
When the sum of these bounds over unused primes is less than $D$, the branch is impossible. This bound depends only on the remaining primes. In particular no statistical estimate enters the exclusion proof.

\begin{table}[ht]
\centering
\small
\begin{tabular}{@{}llrr@{}}
\toprule
Test & Orders & Feasible orders & Recursive calls\\
\midrule
Cross parity $C_1$ & $3,5,\ldots,19$ & none & 225\\
Full $C_2$ & $6,\ldots,46$ & 41 & 928,122\\
Full $C_3$ & $8,\ldots,90$ & none & 425,083,306\\
Full $C_4$ & $91,\ldots,156$ & none & 354,897\\
\bottomrule
\end{tabular}
\caption{Exhaustive small-order tests. Feasibility means that an obstructing interval exists. The counts include pruned calls.}\label{ps:tab:small}
\end{table}

The program \texttt{exhaust.cpp} implements Proposition~\ref{ps:prop:search} and gives the first three rows of Table~\ref{ps:tab:small}. It processes the small odd primes in increasing order and tries all residues from zero upward. At a leaf it scans offsets from the middle outward and consumes the smallest available primes. In the full test both parities are tried unless the first succeeds. An additional run with target one on $4\le n\le46$ gives exactly $17\le n\le46$ as feasible orders.

For $C_4$ the range $n\le90$ is already excluded by the absence of $C_3$. The program \texttt{four.cpp} uses a sharper bound for the fourth row. At each node write $d_i$ for each remaining demand, including zero for inactive offsets. For each future small prime $p$, the greatest possible current gain is
\[
 M_p=\max_{0\le r<p}\sum_{i\equiv r\bmod p}
 \min\{d_i,\lfloor(n-1-r)/p\rfloor\},\qquad 0\le i<n.
\]
Further choices can only decrease these gains. Discard a proposed class if the demand left after choosing it exceeds the sum of $M_p$ over subsequent small primes plus the number of remaining large primes. This explains the smaller search despite the larger orders. At even order reflection interchanges the two parity choices, so one suffices. As a separate check the search finds a cover at $157$.

For $n\le3$ every interval has a member coprime to all others: take the middle label for $n=3$ and either endpoint otherwise. Together with the target-one computation this gives $[1,16]\subseteq\mathcal U_0\subseteq\mathcal U_1\subseteq\mathcal U_2\subseteq\mathcal U_3$, covering all small orders omitted from the full tests.

\subsubsection{Verifying the obstructing intervals}
For each order in Table~\ref{ps:tab:large} first test the sorted capacities of Theorem~\ref{ps:th:cover}. For the remaining orders a row of \texttt{witnesses.txt} lists $t,n$ followed by the chosen residues for consecutive primes beginning at two. Unlisted primes are unrestricted. At the first failure of each test the following residues suffice; the row for $41$ is checked separately.
\[
\begin{array}{ccl}
\toprule
t&n&\text{Residues in increasing prime order}\\
\midrule
1&21&0,1,3,0,1,6,2,1\\
2&41&0,0,2,4,2,5,6,0,6,0,1,1\\
3&91&0,0,2,6,5,1,8,4,19,2,4,11,2,0,35,29,29,29,6,2,0,11,2\\
\bottomrule
\end{array}
\]
For example, at $41$ the second row gives starting value $4\,924\,677\,415\,458$. The program \texttt{check.py} reconstructs a starting value from every row, independently of the credit computation. Starting with $k=0$ and $M=1$, for each new pair $(p,r)$ it replaces
\[
 k\ \longleftarrow\ k+M\big((-k-r)M^{-1}\bmod p\big),
 \qquad M\ \longleftarrow\ Mp,
\]
where the inverse is computed modulo $p$ with the old value of $M$. If the final $k$ is zero it is replaced by $M$. For $i\ne j$ the checker evaluates
$\gcd(k+i,|i-j|)=\gcd(k+i,k+j)$ and counts distinct partners directly. For $t=1$ it checks an even start and uses only even $i$ and odd $j$.

\begin{table}[ht]
\centering
\small
\begin{tabular}{@{}clrrr@{}}
\toprule
Test & Orders & Capacity test passed & Explicit rows & Last explicit order\\
\midrule
$C_1$ & $21,23,\ldots,9999$ & 4,965 & 25 & 75\\
$C_2$ & $47,\ldots,9999$ & 9,720 & 233 & 292\\
$C_3$ & $91,\ldots,9999$ & 9,469 & 440 & 547\\
\bottomrule
\end{tabular}
\caption{The 698 explicit rows supplement the signed-power construction.}\label{ps:tab:large}
\end{table}

\subsubsection{The fourth test}
For $157\le n<10000$, the ordered test in Theorem~\ref{ps:th:four} succeeds at $8481$ orders. For the remaining $1362$ orders, the largest being $1524$, the file \texttt{four.txt} gives $n$ followed by residues in increasing prime order, starting at two. The first row, for $157$, uses
\[
\begin{gathered}
0,0,2,1,2,5,6,0,11,3,28,4,7,10,2,25,6,4,6,2,5,10,\\
55,55,55,55,53,49,25,25,4,0,2,4,2,0.
\end{gathered}
\]
For each offset the program \texttt{four.py} takes the union of all selected classes containing it, removes the offset itself and verifies that at least four distinct offsets remain. For $n\ge10000$ and $a<250000$ the same checker verifies \eqref{ps:c1}--\eqref{ps:c3} by sieving through $10^6$ for $2499\le a<250000$, taking $b=3a+3$ to maximize the left sides. Lemma~\ref{ps:lem:split} covers all larger $a$.

\begin{proof}[Completion of the proofs of Theorems~\ref{ps:th:interval} and~\ref{ps:th:block}]
Table~\ref{ps:tab:small} and the small cases exclude all undesired coverings below the ranges of Table~\ref{ps:tab:large}, except for the exhibited obstruction at $41$. Table~\ref{ps:tab:large} and Corollary~\ref{ps:cor:large} supply the remaining witnesses for $C_1,C_2,C_3$. The target-one full test needs no further computation since $C_2(n)$ implies failure of the ordinary star condition. The fourth test gives precisely $n\ge157$ by Table~\ref{ps:tab:small} and the preceding verification. This proves the assertions.
\end{proof}

\begin{proof}[Proof of Theorem~\ref{ps:th:main}]
Apply Corollary~\ref{ps:cor:conversion} and Theorem~\ref{ps:th:interval} when $m\ge1$. For $m=0$, Proposition~\ref{ps:prop:block} and Theorem~\ref{ps:th:block} give $2r+1<21$, equivalently $r\le9$.
\end{proof}

\subsection{Extremal degrees and diameter}\label{ps:sec:degree}
Let $D(n)$ be the largest maximum degree of a uniformly prime graph on $n$ vertices, and let $D_T(n)$ denote the analogous maximum over trees. These quantities exist because paths admit consecutive labelings.
\begin{corollary}[Sharp maximum degrees through order 156]\label{ps:cor:degree}
For $n\ge4$ the following bounds hold.
\[
\begin{array}{ll}
D_T(n)=D(n)=n-1 & 4\le n\le16,\\
D_T(n)=D(n)=n-2 & 17\le n\le40\ \text{or}\ 42\le n\le46,\\
D_T(n)=D(n)=n-3 & n=41\ \text{or}\ 47\le n\le90,\\
D_T(n)=D(n)=n-4 & 91\le n\le156,\\
D_T(n)\le D(n)\le n-5 & n\ge157.
\end{array}
\]
\end{corollary}
\begin{proof}
A vertex of degree at least $n-1-r$ must receive a label with at most $r$ partners in every interval, so $n\in\mathcal U_r$. For $r=0,1,2,3$ in the respective equality ranges the spider $\mathsf{S}_{n-1-2r,r}$ attains the bound.
\end{proof}

One may ask how far this agreement between arithmetic and graph thresholds persists. For a fixed interval $I$ define
\[
 b(I)=\min_{x\in I}|\{y\in I\setminus\{x\}:\gcd(x,y)>1\}|.
\]
In every order $n$ the graph consisting of a star with $n-1-\max_k b(I_{k,n})$ edges together with enough isolated vertices to give order $n$ is uniformly prime. Indeed one may choose a minimizing label at the hub on each interval. The converse degree bound then gives
\[
 D(n)=n-1-\max_{k\ge1} b(I_{k,n}).
\]
The maximum exists since the values are integers between zero and $n-1$. The difficulty for trees is to attach the vertices that would otherwise be isolated.

In particular, if $n\ge157$ and $n\in\mathcal U_4$, then $D_T(n)=D(n)=n-5$ by Corollary~\ref{ps:cor:conversion}. 

\begin{corollary}
For $n\ge17$ let $\delta(n)$ be the least integer $d$ such that every tree of order $n$ and diameter at least $d$ is uniformly prime, following the upper-threshold condition in~\cite{tree:ZhangLi2026} (Section~4, Question~3). Then $\delta(n)\ge5$ for every odd $n\ge21$ and every $n\ge91$. For each even $n\ge91$, a tree of diameter four witnessing this bound is obtained by subdividing just two distinct edges of a star.
\end{corollary}
\begin{proof}
For odd $n\ge21$ take $\mathsf{S}_{0,(n-1)/2}$. For $n\ge91$ take $\mathsf{S}_{n-5,2}$. Both trees have diameter four and fail uniform primality by Theorem~\ref{ps:th:main}.
\end{proof}

\subsection{All trees of diameter three}
For fixed center labels $x,z$ in an interval $I$, let $A$ and $B$ consist of the labels in $I\setminus\{x,z\}$ coprime to $x$ and $z$, respectively. A double star with $a,b$ leaves at the respective centers, $a+b=|I|-2$, admits these center labels precisely when
\[
 \gcd(x,z)=1,\quad |A|\ge a,\quad |B|\ge b,\quad A\cup B=I\setminus\{x,z\}.
\]
Necessity follows from the incident edges. For sufficiency assign $A\setminus B$ and $B\setminus A$ to their forced centers. Their sizes are at most $a$ and $b$, respectively, by the opposite inequalities. The common labels fill the remaining places. We use this observation to treat all choices of the leaf counts on the same interval.

\paragraph{The worst shape.}
If a double star has just one leaf at its smaller center, its larger center needs a label with at most one partner. The issue is whether this same condition suffices for a balanced double star, whose smaller center may need many more coprime neighbors. We show that it does through order $46$. The interval assertion below concerns all double stars collectively. Failure of the condition rules out the most unbalanced shape.

\begin{theorem}\label{ps:th:diamgap21}
For $4\le n\le46$, an interval of length $n$ labels every double star of that order if and only if some member has at most one partner. Consequently, for $n\ge4$ all trees of order $n$ and diameter three are uniformly prime if and only if
\[
                 4\le n\le40\qquad\text{or}\qquad42\le n\le46.
\]
\end{theorem}
\begin{proof}
Every tree of diameter three is a double star. Indeed, every vertex off a longest path is a leaf attached to one of its internal vertices. Write $a\ge b\ge1$ for the numbers of leaves at the two centers, so $a+b=n-2$. The tree $\mathsf{S}_{n-3,1}$ has diameter three. Its larger center has only one nonneighbor besides itself, giving the necessary interval condition. For $n=4,5$ this is the only shape and Theorem~\ref{ps:lem:hub} gives sufficiency. Once the interval assertion is proved, Theorem~\ref{ps:th:interval} gives the claimed orders up to $46$, and $\mathsf{S}_{n-3,1}$ fails at every larger order by Theorem~\ref{ps:th:main}.

For sufficiency, take an interval of length $6\le n\le46$ containing a label $x$ with at most one partner. We seek a second label $z$ coprime to $x$ and to its partner $y$ if present, with at least $\lfloor n/2\rfloor$ coprime neighbors in the interval. Then put $x,z$ at the centers with $a,b$ leaves respectively. Since $b+1\le\lfloor n/2\rfloor$, we may choose $b$ neighbors of $z$ other than $x$, including $y$ when present. All remaining labels are coprime to $x$.

For $6\le n\le16$ take $x$ universal by Theorem~\ref{ps:th:interval} and choose $z\ne x$ coprime to six, possible in any six consecutive positions. Among the first $s$ positive distances for $0\le s\le15$, at least $\lceil s/2\rceil$ have no prime factors other than two and three, as seen from
\[
                         1,2,3,4,6,8,9,12.
\]
Each such distance gives a coprime neighbor of $z$ whenever available. Adding the bounds on both sides of $z$ proves the claim.

Now suppose $17\le n\le46$. If $x$ is universal, choose $z\ne x$ coprime to $30$ after omitting the two outermost positions at each end. Every ten consecutive integers include at least two integers coprime to $30$, by inspection modulo $30$. Otherwise $x$ is odd, since an even label has several even partners. A prime $p$ dividing both $x$ and $y$ has exactly two multiples in the interval. Thus $p>5$, $|x-y|=p$ and $y$ is even. On the longer side of $y$ (either in a tie), consider the labels at distances $1,3,5$. They are odd. The differences between them are two or four, so at most one is divisible by three and at most one by five. Choose one coprime to $30$ as $z$. Since $|z-y|$ divides $15$, we have $\gcd(z,y)=1$. Also $z\ne x$ and $\gcd(z,x)=1$, since the only partner of $x$ is $y$.

The distances up to $45$ having all prime divisors in $\{2,3,5\}$ are
\[
 1,2,3,4,5,6,8,9,10,12,15,16,18,20,24,25,27,30,32,36,40,45.
\]
Write $F(s)$ for their count through $s$. For $0\le s\le42$ the list gives $F(s)\ge\lceil s/2\rceil$. If the two sides of $z$ have lengths $u\le v$, then $u+v=n-1$ and $u\ge1$ by construction. Indeed in the partner case the chosen direction has length at least eight and we move between one and five steps. The case $v\le42$ follows as before. If $v=43$, then $u=1$ or $2$ and $F(u)+F(43)=u+21\ge\lfloor n/2\rfloor$. The only case left is $(u,v)=(1,44)$ at order $46$. Here $z$ was selected using the partner $y$. The prime $p$ is at most $45$, so $7\le p\le43$. Since $p\mid y$ and $\gcd(z,y)=1$, the label at distance $p\le44$ on the longer side is coprime to $z$. This supplies one additional neighbor beyond the $F(1)+F(44)=22$ already counted, since $p$ is absent from the list. Thus the degree is at least $23$ even in this case.
\end{proof}

\begin{corollary}\label{ps:cor:gaporders}
At every odd order $21\le n\le39$, and at $43$ and $45$, some trees of diameters two and four fail uniform primality while every tree of diameter three is uniformly prime.
\end{corollary}
\begin{proof}
Use the star and $T_{(n-1)/2}$ in Theorem~\ref{ps:th:main}, followed by Theorem~\ref{ps:th:diamgap21}.
\end{proof}

Consequently, if Question~3 of Section~4 in~\cite{tree:ZhangLi2026} requires a counterexample at \emph{each} smaller attainable diameter, no such threshold exists at order $21$. The least sufficient diameter defined above still exists, since paths are uniformly prime. The monotonicity conjecture in Question~5 is disproved by Theorem~\ref{thm:diameter-nonmonotone}, which establishes $\delta(21)=5$ and $\delta(22)=3$ for the least sufficient diameter.

\section{A second gap in the admissible orders}\label{ps:sec:secondgap}

For four subdivided edges the first failure again precedes a return to uniform primality. This time the gap has length three.

\begin{theorem}\label{ps:th:secondgap}
The sets of admissible lengths satisfy
\[
 \mathcal U_4=[1,284]\cup[288,312],\qquad [1,408]\subseteq\mathcal U_5.
\]
For $m\ge1$ the spider $\mathsf{S}_{m,4}$ is therefore uniformly prime through order $284$, fails at $285,286,287$, is uniformly prime from $288$ through $312$, and fails at every order at least $313$. Every $\mathsf{S}_{m,r}$ with $m\ge1$, $r\ge5$ and $n\le 408$ is uniformly prime.
\end{theorem}

\begin{lemma}[Endpoint extensions]
Suppose $t\ge2$, $n\ge2(t+1)$ and every member of an interval of length $n$ has at least $t$ partners. One may adjoin the neighboring even integer at either odd endpoint, or at both odd endpoints, preserving the property.
\end{lemma}
\begin{proof}
The interval cannot contain one. Each new label is even and has at least $\lfloor n/2\rfloor$ even partners among the old labels. No old partnership is lost.
\end{proof}
In particular, if $C_t(n)$ holds and $C_t(n+1)$ fails, every witnessing interval of length $n$ has two even endpoints. Thus each finite run of failures in this range ends at an odd order. The witnesses at $287$ necessarily have this form.

\subsection{A repair for five partners}
\begin{lemma}\label{ps:lem:singlecontact}
Suppose $x$ is odd and a run has at most one pair of consecutive marked positions. Then it admits the pairing of Lemma~\ref{ps:lem:repair}, regardless of the number of marks.
\end{lemma}
\begin{proof}
Use consecutive pairs, setting aside position one if the length is odd. Suppose a pair $(y-1,y)$ consists of two marks. Choose a prime $q\mid\gcd(x,y-1)$. Replace the pairs on $[y-q,y]$ by the pair $(y-q,y)$ and consecutive pairs on $[y-q+1,y-1]$. Indeed $y-q\ge1$ and has the parity of $y-1$, so this block consists of whole pairs. The two endpoint labels differ by $q$ and are congruent to $\varepsilon$ modulo $q$. Position $y-q$ is unmarked, since otherwise $y-q>1$ and $y-q-1$ would be a positive multiple of $q$, giving another consecutive pair of marks. No consecutive pair left in the pairing contains two marks.
\end{proof}

\begin{theorem}\label{ps:th:fivehub}
For $m\ge1$ and $0\le2j\le m-1$, the graph $H(m,5,j)$ admits a labeling on a given interval of its order if and only if the interval has a member with at most five partners.
\end{theorem}
\begin{proof}
The hub degree gives necessity. For $n\le40$ take a member with at most one partner by Theorem~\ref{ps:th:interval}. Consecutive pairing on each side, leaving position one free on odd runs, suffices. For $n\ge41$ choose $x$ with at most five partners. No prime at most five divides $x$, since even for five there are at least eight multiples in the interval.

Fix a run of length $L$. Each prime $p\mid x$ with $p\le L$ contributes the marks $p,2p,\ldots,c_pp$, where $c_p=\lfloor L/p\rfloor$. These lists are disjoint, since $L\ge pq$ for distinct such primes would give at least seven marks. Thus $\sum c_p\le5$. We show that there is at most one adjacency among the marks.

Every adjacency uses an even mark. If there is exactly one even mark, it is $2p$. Any marked neighbor must itself be prime, since a proper prime divisor $q$ shared with $x$ would give a different even mark $2q$ (the neighbor is an odd multiple at least $3q$). Both $2p-1$ and $2p+1$ cannot be prime, since one is divisible by three and exceeds three.

If there are at least two even marks and some $c_p\ge4$, there is at most one mark outside that list, adjacent to at most one of its members. Otherwise there are two primes $p<q$ with counts at least two. If both counts are two, then $2q\le L<3p$. The four marks $p,q,2p,2q$ are pairwise nonconsecutive. The only possible extra mark is an odd prime and cannot neighbor both $2p$ and $2q$, which differ by at least four. In the remaining case the counts are three and two. The only possible contacts are between $q$ and $2p$, and between $3p$ and $2q$. Both would imply
\[
 p\le 2|2p-q|+|2q-3p|=3,
\]
a contradiction. This proves the assertion. Apply Lemma~\ref{ps:lem:singlecontact} on both runs and allocate the pairs as in Theorem~\ref{ps:lem:hub}.
\end{proof}

\subsection{Five partners at every position}
We extend the notation $C_t(n)$ to $t=5,6$. For $n\ge313$ put
\[
 u=\lfloor(n-1)/5\rfloor,\quad a=2u,\quad b=n-1-a,\quad B=\lfloor b/2\rfloor.
\]
In the block $[-a,b]$ make five requests at each signed power of two of absolute value at least two, each of capacity $\max(a+i,b-i)$ at coordinate $i$. For every prime $u<q\le B$ make two requests of capacity $a+2q$ at $2q$.

\begin{lemma}\label{ps:lem:fiverequests}
If the requests can be served by distinct primes larger than $B$ within their capacities, then $C_5(n)$ holds.
\end{lemma}
\begin{proof}
Choose the odd class modulo two and the zero class for every odd prime at most $B$. Odd coordinates receive even labels. For each odd prime $p\le u$, the six coordinates $-2p,-p,0,p,2p,3p$ are present. This covers zero and every coordinate divisible by such a prime. A remaining nonzero even coordinate that is not a signed power of two has an odd prime divisor $q>u$. Its absolute value is at least $2q$, hence $q\le B$. Since $2q>a$ and $4q>b$, the coordinate is $2q$. The positions $-q,0,q$ supply three partners, as $B\le a$. A prime assigned to a request at $i$ selects the class of $i$ and gives a partner at that prime distance. At $2q$ the distances already used are $3q,2q,q$, none a prime above $B$. Distinct assigned primes thus supply all required partners.
\end{proof}

Write $A=5(\lfloor\log_2 a\rfloor+\lfloor\log_2 b\rfloor)$ and $J=\pi(B)$. Sufficient conditions are
\[
 A+J\le\pi(\lfloor5u/2\rfloor),\qquad
 A+3J\le\pi(4u)+2\pi(u).
\]
Indeed, assign the first $A$ primes above $B$ to the powers of two and the next $2(J-\pi(u))$ primes to the other requests. The respective minimum capacities are at least $\lfloor5u/2\rfloor$ and $4u$.

For $2000\le u<200000$ a sieve verifies both inequalities with $b=3u+4$, the worst case. For $N=5u\ge10^6$ put $X=N/\log N$. By Rosser and Schoenfeld~\cite[(3.2), (3.5)]{tree:RosserSchoenfeld1962},
\[
 J\le\pi(0.3N)+2<0.372X+2,\qquad
 \pi(cN)>cX\quad(c=0.2,0.5,0.8).
\]
Indeed $(\log N/\log(0.3N))(1+1.5/\log(0.3N))$ decreases and is below $1.24$ at $10^6$. Also $A+6\le10\log_2 N+6<0.004X$ by evaluation at $10^6$ and monotonicity of $(\log N)^2/N$ and $(\log N)/N$. The two inequalities follow since $0.376<0.5$ and $1.120<1.2$.

For $313\le n\le10000$ we use the ordered test of Lemma~\ref{ps:lem:greedy} directly. It leaves $1001$ orders, the largest $1313$. For these and $285,286,287$, the file \texttt{five.txt} gives residues starting at prime two. The checker \texttt{five.py} verifies the sieve bounds, the ordered test and every row by direct unions of residue classes. It also reconstructs the intervals at $285$--$287$ and $313$--$349$ by the Chinese remainder theorem and checks all pairwise gcds. For example, at $285$ the residues in increasing prime order are
\[
\begin{gathered}
0,1,0,5,2,2,13,1,0,0,22,9,17,12,2 ,\\
7,11,25,3,0,63,21,24,1,27,6,3,59,63,51 ,\\
27,17,10,137,129,111,111,111,111,111,71,32,30,28,24 ,\\
59,59,59,51,51,51,27,21,21,12,11,10,8,2,0.
\end{gathered}
\]
Thus $C_5(n)$ holds at $285,286,287$ and for all $n\ge313$.

\subsection{Exhaustion and the degree jump}
\begin{proof}[Proof of Theorem~\ref{ps:th:secondgap}]
For the reverse assertions we use the demand search of Subsection~\ref{ps:sec:finite}. By Lemma~\ref{ps:lem:credits} the credit test is exact through target six. Only necessity is needed for the exclusions.

Except for the target-five tests at $304$--$312$, the program \texttt{five.cpp} exhausts both parity choices up to reflection. After choosing the classes for $3,5,7,11$, it orders each remaining small prime's classes by decreasing current gain. These stored gains are upper bounds at all descendants, so the scan for a current maximum stops when the next bound cannot improve it. A class with initial gain zero can be replaced by any other class for the same prime without harming feasibility. At least one positive choice exists whenever there is outstanding demand, since every offset has a neighbor at distance $p$ for $2p<n$. The large primes are matched to residual demands by Lemma~\ref{ps:lem:greedy}.

For $304\le n\le312$ the program \texttt{center.cpp} adds the following test. Put $E_h=\{i:\max(i,n-1-i)\le h\}$ for $0\le i<n$. For each unused small prime let $M_p(E_h)$ be its maximum gain restricted to $E_h$. Necessarily
\[
 \sum_{i\in E_h}d_i\le
 \sum_{p\ \mathrm{unused},\,2p<n}M_p(E_h)
 +\#\{p\text{ prime}:n/2\le p\le h\}.
\]
Indeed a large prime can serve at most one active offset and cannot reach any offset in $E_h$ if it exceeds $h$. Once the remaining primes are at least $n/3$, we check this inequality for each integer $\lfloor n/2\rfloor\le h<n$. With only large primes left these are exactly the ordered capacity conditions. The nine searches exhaust $658{,}993{,}843$ recursive calls in total.
\[
\begin{array}{ccl}
\text{Target}&\text{Orders searched}&\text{Feasible assignments}\\ \hline
5&157\text{--}284,\quad288\text{--}312&\text{none}\\
6&285\text{--}408&\text{none}
\end{array}
\]
Together with $[1,156]=\mathcal U_3$ and the constructions above, this proves the interval assertions. The graph assertions follow from Corollary~\ref{ps:cor:conversion} and Theorem~\ref{ps:th:fivehub}, using the same triangle deletion for $r>5$.

\paragraph{Independent arithmetic check.}
The directory \texttt{anc/treesII/S1} contains a second implementation of the exclusion tests. Its search counts refer to this implementation alone.
The program \texttt{second.cpp} indexes only active offsets, writing $i=2j+e$ for fixed parity $e$. For an odd prime $p<n/2$, the $p$ classes correspond to $j$ modulo $p$ because two is invertible modulo $p$. At a representative $i$ the credit of its class is
$\lfloor i/p\rfloor+\lfloor(n-1-i)/p\rfloor$, counting the other positions on both sides. A branch with zero gain can be omitted while demand remains, since a class through any unsatisfied position has positive gain and adding credits never harms feasibility.

For a residual demand vector $d$, let $R(d)$ be the maximum number of its requests that the large primes can serve. Process requests in decreasing capacity, discarding primes larger than the current capacity and using the largest remaining eligible prime whenever possible. This maximizes the number served. In an optimal matching, move the largest eligible prime to the current request if necessary. If it was assigned later, transfer the current request's smaller prime to that later request when one is available. If the current request was unserved, leave the later request unserved instead. Either exchange preserves cardinality. If the prime was unused, assign it here, releasing any previous assignment. Induction proves the claim.

At any node with unused small primes $P$, a necessary condition is
\[
  \sum_i d_i\le R(d)+\sum_{p\in P} M_p,
\]
where $M_p$ is the maximum current gain defined in Section~\ref{ps:sec:finite}. Both terms on the right can only decrease as requests are removed. For a proposed class replace its prime's maximum by the actual gain. Once $P$ is empty the test is exact for the credit problem. The supplementary file \texttt{second.txt} records the results, including positive controls at $21$ for the cross-parity test and at $17,41,91,157,285$ for successive full targets. Both implementations use the same credit model and gain bounds. The second uses a different matching test and reads no reference counts. For target six only necessity is used.

The $523$ entries of \texttt{second.txt} were reproduced with $1217259951$ recursive calls in total. The $132$ entries at targets five and six requiring at least $100000$ calls account for $1213826273$ calls. Of the $70$ target-five entries in this subset only $n=285$ is feasible, and all $62$ target-six entries are infeasible. The files \texttt{remaining.py} and \texttt{remaining.txt} permit separate verification of this subset.
\end{proof}

\begin{corollary}\label{ps:cor:jump}
For $157\le n\le 408$ we have
\[
 D_T(n)=D(n)=
 \begin{cases}
 n-5 & n\in\mathcal U_4,\\
 n-6 & n\notin\mathcal U_4.
 \end{cases}
\]
In particular the common value is $n-5$ on $[157,284]\cup[288,312]$ and $n-6$ on $[285,287]\cup[313,408]$. It rises from $281$ to $283$ in passing from order $287$ to $288$. For all $n\ge313$ we have $D(n)\le n-6$.
\end{corollary}
\begin{proof}
The upper bounds follow from the necessary hub condition applied to a maximum-degree vertex and $\mathcal U_3=[1,156]$. For equality use $\mathsf{S}_{n-9,4}$ or $\mathsf{S}_{n-11,5}$, respectively.
\end{proof}

\paragraph{Verification files.}
The supplementary directory \texttt{partial\_stars} contains the C++17 programs
\texttt{exhaust.cpp} and \texttt{four.cpp} for Table~\ref{ps:tab:small}, and the Python programs \texttt{check.py} and \texttt{four.py} for the capacity tests and the residue certificates \texttt{witnesses.txt} and \texttt{four.txt}. The latter two programs require Python 3.9 or later with the standard library. The row at length $41$ is checked separately in \texttt{check.py}. The same directory includes \texttt{five.cpp}, \texttt{center.cpp}, \texttt{five.py} and \texttt{five.txt} for Section~\ref{ps:sec:secondgap}.

\chapter{Uniformly prime caterpillars}\label{nav:chap:caterpillars}

\section{Arithmetic backbones and caterpillars}\label{nav:sec:caterpillars}
\begin{definition}[Uniform caterpillar]\label{def:uniform-caterpillar}
For $n\ge1$, write $T_n^m=P_n^{(m)}$ for the caterpillar with $m$ leaves at each backbone vertex, using the notation of Section~\ref{cat:sec:arithmetic-backbones}.
\end{definition}

More generally let $T(m_1,\ldots,m_n)$ have $m_i$ pendant leaves at the $i$th vertex of a path. We give two ways of choosing the backbone labels. Up to fifteen leaves the centers of adjacent star blocks are automatically coprime. For larger stars, grouping two or three consecutive vertices allows their leaves to share a pool of labels. Both constructions allow unequal leaf counts.

\begin{figure}[!htbp]
\centering
\begin{tikzpicture}[x=1cm,y=1cm,font=\small,dot/.style={circle,fill=black,inner sep=2pt},core/.style={circle,fill=blue!65!black,inner sep=2.7pt},leaf/.style={circle,fill=black!65,inner sep=1.8pt},term/.style={circle,fill=teal!70!black,inner sep=2.8pt},num/.style={circle,draw,fill=white,inner sep=1.5pt,minimum size=5.5mm},numblue/.style={num,draw=blue!70!black,fill=blue!9},numred/.style={num,draw=red!65!black,fill=red!8},boxnode/.style={rectangle,rounded corners=2pt,draw,fill=white,inner sep=3pt},blue/.style={blue!65!black,semithick},light/.style={black!60},red/.style={red!65!black,semithick}]
\coordinate (p0) at (0.000,0.000);
\coordinate (p1) at (1.360,0.000);
\coordinate (p2) at (2.720,0.000);
\coordinate (p3) at (4.080,0.000);
\coordinate (f00) at (0.487,0.635);
\coordinate (f01) at (0.000,0.800);
\coordinate (f02) at (-0.487,0.635);
\coordinate (f10) at (1.847,0.635);
\coordinate (f11) at (1.360,0.800);
\coordinate (f12) at (0.873,0.635);
\coordinate (f20) at (3.207,0.635);
\coordinate (f21) at (2.720,0.800);
\coordinate (f22) at (2.233,0.635);
\coordinate (f30) at (4.567,0.635);
\coordinate (f31) at (4.080,0.800);
\coordinate (f32) at (3.593,0.635);
\coordinate (large0) at (6.250,0.000);
\coordinate (large1) at (8.500,0.000);
\coordinate (lf00) at (6.893,0.766);
\coordinate (lf01) at (6.635,0.923);
\coordinate (lf02) at (6.343,0.996);
\coordinate (lf03) at (6.042,0.978);
\coordinate (lf04) at (5.760,0.872);
\coordinate (lf05) at (5.523,0.686);
\coordinate (lf06) at (5.351,0.438);
\coordinate (lf07) at (5.261,0.151);
\coordinate (lf08) at (5.261,-0.151);
\coordinate (lf09) at (5.351,-0.438);
\coordinate (lf010) at (5.523,-0.686);
\coordinate (lf011) at (5.760,-0.872);
\coordinate (lf012) at (6.042,-0.978);
\coordinate (lf013) at (6.343,-0.996);
\coordinate (lf014) at (6.635,-0.923);
\coordinate (lf015) at (6.893,-0.766);
\coordinate (lf10) at (7.857,-0.766);
\coordinate (lf11) at (8.115,-0.923);
\coordinate (lf12) at (8.407,-0.996);
\coordinate (lf13) at (8.708,-0.978);
\coordinate (lf14) at (8.990,-0.872);
\coordinate (lf15) at (9.227,-0.686);
\coordinate (lf16) at (9.399,-0.438);
\coordinate (lf17) at (9.489,-0.151);
\coordinate (lf18) at (9.489,0.151);
\coordinate (lf19) at (9.399,0.438);
\coordinate (lf110) at (9.227,0.686);
\coordinate (lf111) at (8.990,0.872);
\coordinate (lf112) at (8.708,0.978);
\coordinate (lf113) at (8.407,0.996);
\coordinate (lf114) at (8.115,0.923);
\coordinate (lf115) at (7.857,0.766);
\draw (p0)--(p1);
\draw (p1)--(p2);
\draw (p2)--(p3);
\draw[light] (p0)--(f00);
\draw[light] (p0)--(f01);
\draw[light] (p0)--(f02);
\draw[light] (p1)--(f10);
\draw[light] (p1)--(f11);
\draw[light] (p1)--(f12);
\draw[light] (p2)--(f20);
\draw[light] (p2)--(f21);
\draw[light] (p2)--(f22);
\draw[light] (p3)--(f30);
\draw[light] (p3)--(f31);
\draw[light] (p3)--(f32);
\draw (large0)--(large1);
\draw[light] (large0)--(lf00);
\draw[light] (large0)--(lf01);
\draw[light] (large0)--(lf02);
\draw[light] (large0)--(lf03);
\draw[light] (large0)--(lf04);
\draw[light] (large0)--(lf05);
\draw[light] (large0)--(lf06);
\draw[light] (large0)--(lf07);
\draw[light] (large0)--(lf08);
\draw[light] (large0)--(lf09);
\draw[light] (large0)--(lf010);
\draw[light] (large0)--(lf011);
\draw[light] (large0)--(lf012);
\draw[light] (large0)--(lf013);
\draw[light] (large0)--(lf014);
\draw[light] (large0)--(lf015);
\draw[light] (large1)--(lf10);
\draw[light] (large1)--(lf11);
\draw[light] (large1)--(lf12);
\draw[light] (large1)--(lf13);
\draw[light] (large1)--(lf14);
\draw[light] (large1)--(lf15);
\draw[light] (large1)--(lf16);
\draw[light] (large1)--(lf17);
\draw[light] (large1)--(lf18);
\draw[light] (large1)--(lf19);
\draw[light] (large1)--(lf110);
\draw[light] (large1)--(lf111);
\draw[light] (large1)--(lf112);
\draw[light] (large1)--(lf113);
\draw[light] (large1)--(lf114);
\draw[light] (large1)--(lf115);
\node[core] at (p0) {};
\node[core] at (p1) {};
\node[core] at (p2) {};
\node[core] at (p3) {};
\node[leaf] at (f00) {};
\node[leaf] at (f01) {};
\node[leaf] at (f02) {};
\node[leaf] at (f10) {};
\node[leaf] at (f11) {};
\node[leaf] at (f12) {};
\node[leaf] at (f20) {};
\node[leaf] at (f21) {};
\node[leaf] at (f22) {};
\node[leaf] at (f30) {};
\node[leaf] at (f31) {};
\node[leaf] at (f32) {};
\node[core] at (large0) {};
\node[core] at (large1) {};
\node[leaf] at (lf00) {};
\node[leaf] at (lf01) {};
\node[leaf] at (lf02) {};
\node[leaf] at (lf03) {};
\node[leaf] at (lf04) {};
\node[leaf] at (lf05) {};
\node[leaf] at (lf06) {};
\node[leaf] at (lf07) {};
\node[leaf] at (lf08) {};
\node[leaf] at (lf09) {};
\node[leaf] at (lf010) {};
\node[leaf] at (lf011) {};
\node[leaf] at (lf012) {};
\node[leaf] at (lf013) {};
\node[leaf] at (lf014) {};
\node[leaf] at (lf015) {};
\node[leaf] at (lf10) {};
\node[leaf] at (lf11) {};
\node[leaf] at (lf12) {};
\node[leaf] at (lf13) {};
\node[leaf] at (lf14) {};
\node[leaf] at (lf15) {};
\node[leaf] at (lf16) {};
\node[leaf] at (lf17) {};
\node[leaf] at (lf18) {};
\node[leaf] at (lf19) {};
\node[leaf] at (lf110) {};
\node[leaf] at (lf111) {};
\node[leaf] at (lf112) {};
\node[leaf] at (lf113) {};
\node[leaf] at (lf114) {};
\node[leaf] at (lf115) {};
\node at (2.040,-0.600) {$T_4^3$};
\node at (7.375,-1.400) {$T_2^{16}$};
\end{tikzpicture}
\caption[Caterpillars with three and sixteen leaves per center]{The caterpillar $T_4^3$ and the large-leaf example $T_2^{16}$. In $T_n^m$, all $n$ backbone vertices have exactly $m$ pendant leaves.}
\label{fig:caterpillar-family}
\end{figure}
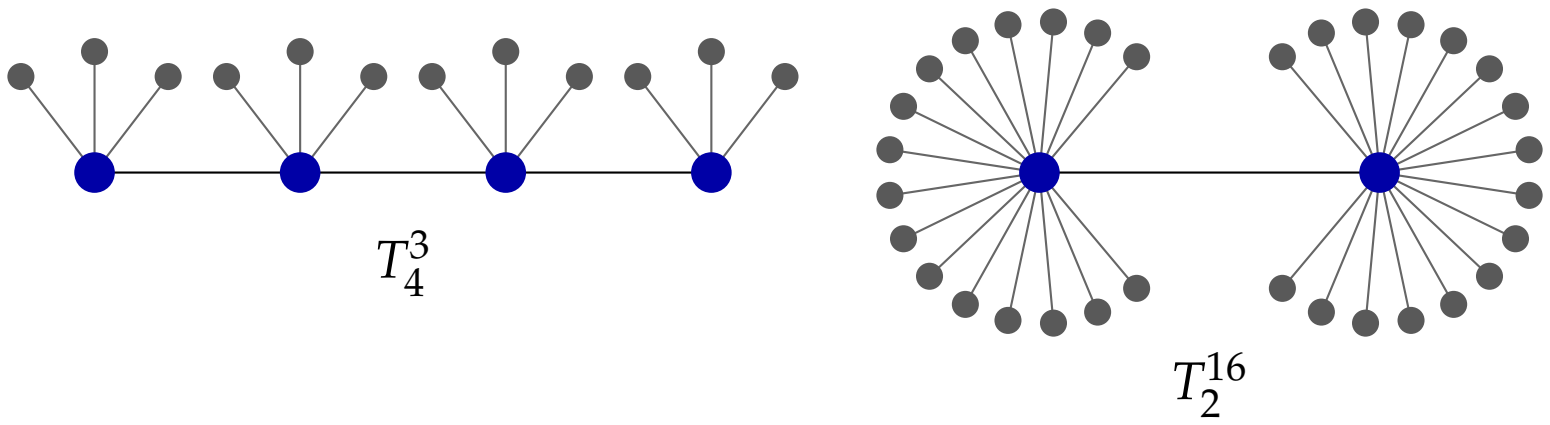

\begin{lemma}[Coprimality across a cut]\label{cat:lem:cut}
Let $I,J$ be adjacent disjoint integer intervals, with $I$ first. Suppose $x\in I$ and $y\in J$ are odd and each is coprime to every other member of its own interval. Then $\gcd(x,y)=1$.
\end{lemma}
\begin{proof}
A common prime $p$ would be odd. Since $y-x$ is even and divisible by $p$, it is at least $2p$. Thus $x+p$ lies strictly between the centers. In $I$ it conflicts with $x$, and in $J$ it conflicts with $y$.
\end{proof}

\begin{theorem}[Independent choices of star centers]\label{cat:thm:short-blocks}
If $1\le m_i\le15$ for every $i$, then $T(m_1,\ldots,m_n)$ is uniformly prime. In each consecutive block of size $m_i+1$ any odd label coprime to all the others can serve as the center. The upper bound is best possible for a statement allowing $n=1$.
\end{theorem}
\begin{proof}
Partition the given interval in backbone order into blocks of the indicated sizes. The Pillai--Brauer theorem, in the form $\mathcal U_0=[1,16]$ of Theorem~\ref{ps:th:interval}, supplies a label coprime to all the others in each block. In a block of length at least four such a label must be odd, since the block contains two even numbers. In lengths two and three any odd member works. Assign the remaining labels of each block to its leaves. Lemma~\ref{cat:lem:cut} supplies every backbone edge independently of the choices made in the blocks. For $n=1$ the next value gives $K_{1,16}$, which fails by the same interval theorem.
\end{proof}

\paragraph{Other backbones.}
For a backbone with additional edges, the cut lemma controls consecutive positions only. The fixed-offset constructions of Theorems~\ref{cat:thm:binary-backbone} and~\ref{cat:thm:smooth-backbone} allow arbitrary edges of power-of-two index difference for one or three leaves, and arbitrary edges of $3$-smooth index difference for five leaves.

\begin{corollary}[A nonpath tree backbone]
\label{cat:cor:star-backbone}
Let $H=K_{1,4}$ with center $v_1$ and leaves $v_2,v_3,v_4,v_5$.
Then $H^{(1)},H^{(3)},H^{(5)}$ are uniformly prime trees of
orders $10,20,30$, respectively.
\end{corollary}
\begin{proof}
The backbone edge-index differences are $1,2,3,4$.
They are all three-smooth, so Theorem~\ref{cat:thm:smooth-backbone}
applies to $H^{(5)}$. For $H^{(1)}$ and $H^{(3)}$,
reorder the vertices so that the hub has index $3$ and its
four leaves have indices $1,2,4,5$. The differences are
$2,1,1,2$, all powers of two, so
Theorem~\ref{cat:thm:binary-backbone} applies.
\end{proof}

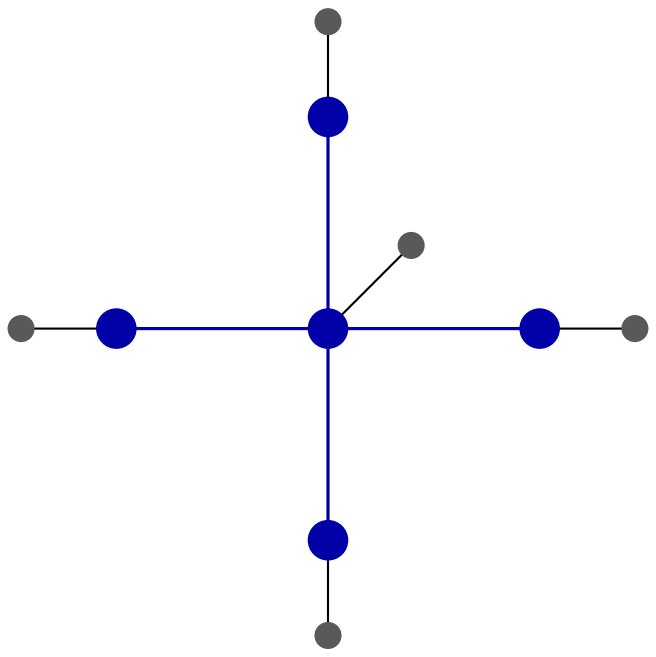
\begin{figure}[!htbp]
\centering
\begin{tikzpicture}[x=1cm,y=1cm,font=\small,dot/.style={circle,fill=black,inner sep=2pt},core/.style={circle,fill=blue!65!black,inner sep=2.7pt},leaf/.style={circle,fill=black!65,inner sep=1.8pt},term/.style={circle,fill=teal!70!black,inner sep=2.8pt},num/.style={circle,draw,fill=white,inner sep=1.5pt,minimum size=5.5mm},numblue/.style={num,draw=blue!70!black,fill=blue!9},numred/.style={num,draw=red!65!black,fill=red!8},boxnode/.style={rectangle,rounded corners=2pt,draw,fill=white,inner sep=3pt},blue/.style={blue!65!black,semithick},light/.style={black!60},red/.style={red!65!black,semithick}]
\coordinate (hub) at (0.000,0.000);
\coordinate (s0) at (-1.400,0.000);
\coordinate (l0) at (-2.030,0.000);
\coordinate (s1) at (0.000,1.400);
\coordinate (l1) at (0.000,2.030);
\coordinate (s2) at (1.400,0.000);
\coordinate (l2) at (2.030,0.000);
\coordinate (s3) at (0.000,-1.400);
\coordinate (l3) at (0.000,-2.030);
\coordinate (hubleaf) at (0.550,0.550);
\draw[blue] (hub)--(s0);
\draw (s0)--(l0);
\draw[blue] (hub)--(s1);
\draw (s1)--(l1);
\draw[blue] (hub)--(s2);
\draw (s2)--(l2);
\draw[blue] (hub)--(s3);
\draw (s3)--(l3);
\draw (hub)--(hubleaf);
\node[core] at (hub) {};
\node[core] at (s0) {};
\node[leaf] at (l0) {};
\node[core] at (s1) {};
\node[leaf] at (l1) {};
\node[core] at (s2) {};
\node[leaf] at (l2) {};
\node[core] at (s3) {};
\node[leaf] at (l3) {};
\node[leaf] at (hubleaf) {};
\end{tikzpicture}
\caption[The decorated star backbone]{The nonpath backbone example $K_{1,4}^{(1)}$ from Corollary~\ref{cat:cor:star-backbone}: the five blue vertices form a star, and each receives one new leaf. The three- and five-leaf decorations use the same backbone.}
\label{fig:star-backbone-tree}
\end{figure}

\section{Sharing leaf labels among consecutive centers}\label{nav:sec:large-caterpillars}

\begin{theorem}[Variable leaf counts in pairs and triples]\label{cat:thm:variable}
Suppose the backbone can be partitioned into consecutive groups of $t=2$ or $3$ vertices. If every $m_i\ge14$ and each group $G$ satisfies
\[
 \sum_{i\in G}m_i\le23|G|,
\]
then $T(m_1,\ldots,m_n)$ is uniformly prime. In particular, for $n\ge2$ the leaf counts may be chosen independently in $[14,23]$.
\end{theorem}

For example, repeating the pair $(32,14)$ satisfies the bound with equality. Within a group only the total determines the block length. A lower bound on each individual capacity suffices for the matching argument.

\begin{lemma}[Capacitated Hall criterion]\label{cat:lem:hall1617}
Fix distinct center labels $c_1,\ldots,c_t$ with consecutive centers coprime. Let $R$ be the remaining labels, with $|R|=\sum_i m_i$. For each $x\in R$ let $A(x)$ be the indices of the centers to which $x$ may be assigned. An assignment with exactly $m_i$ labels at center $i$ exists if and only if
\[
 |\{x\in R:A(x)\subseteq J\}|\le\sum_{i\in J}m_i
 \qquad(J\subseteq\{1,\ldots,t\}).
\]
\end{lemma}
\begin{proof}
Necessity follows by counting available positions. Replace center $i$ by $m_i$ identical slots. For any subset of labels take $J$ to be the union of their allowed sets. The inequality gives at least as many neighboring slots as labels, so Hall's theorem supplies the matching. Equality of the totals fills every slot.
\end{proof}

Put $Q=30030=2\cdot3\cdot5\cdot7\cdot11\cdot13$. Call a positive difference smooth here if all its prime divisors divide $Q$. A center coprime to $Q$ is coprime to every label at smooth distance. For a group of $t$ centers use a block of length $L=t+\sum_{i\in G}m_i$, so $15t\le L\le24t$. Choose offsets $0\le u_1<\cdots<u_t<L$. For each unused offset $x$, put
\[
 A(x)=\{i:|x-u_i|\text{ is smooth}\}.
\]
We require
\begin{equation}\label{cat:eq:capacity}
 \#\{x\text{ unused}:A(x)\subseteq J\}\le14|J|
 \qquad(J\subsetneq\{1,\ldots,t\}).
\end{equation}
The empty set tests that every label has a possible center. The full set was omitted because its Hall inequality is automatic. Thus the same offsets work for every allowed distribution of the $L-t$ leaves.

\begin{lemma}[Compatible groups]\label{cat:lem:transitions}
There is a set of $35964$ pairs $(r,p)$, with $r$ a residue modulo $Q$ and $1\le p\le23$, having the following properties.
\begin{enumerate}
\item For each $r$ the set contains $(r,p)$ with $p$ the least positive integer such that $\gcd(r-p,Q)=1$.
\item From each pair and for every $t\in\{2,3\}$ and $15t\le L\le24t$, one can choose offsets satisfying~\eqref{cat:eq:capacity}, with all $r+u_i$ coprime to $Q$, such that
\[
 p+u_1,\quad u_2-u_1,\quad\ldots,\quad u_t-u_{t-1}
\]
are smooth and the pair $((r+L)\bmod Q,L-u_t)$ is in the set.
\end{enumerate}
\end{lemma}
\begin{proof}[Finite verification]
Start with the pairs in part 1. For every unprocessed pair try each of the $19$ lengths for two centers and $28$ lengths for three. Among legal choices select the largest last offset, then the smallest first offset, then the smallest middle offset if present. Insert the resulting pair if new. This procedure terminates with no missing choice after $35964\cdot47=1690308$ transitions. The largest outgoing distance is $23$ and the largest joining difference is $48$. Appendix~\ref{nav:app:caterpillars} gives the enumeration and the exact tests. Each test depends only on the offsets and $r$, hence applies to the whole residue class.
\end{proof}

\begin{proof}[Proof of Theorem~\ref{cat:thm:variable}]
Process the groups from left to right. For a block starting at $a$ put $r=a\bmod Q$. After the first group, $p$ records the distance from $a$ back to the last center of the preceding group. In the first group initialize $p$ by part 1 of Lemma~\ref{cat:lem:transitions} and ignore the incoming edge. Place the centers at $a+u_i$. The smooth differences give the backbone edges, including the edge from $a-p$ whenever present. Lemma~\ref{cat:lem:hall1617} assigns all leaves by~\eqref{cat:eq:capacity}. The next block begins at $a+L$, exactly $L-u_t$ beyond the current last center. Part 2 therefore permits the next step regardless of the remaining group sizes. Finally, every $n\ge2$ is a sum of twos and threes.
\end{proof}

\begin{corollary}[Uniform caterpillars through twenty-three leaves]\label{cat:thm:uniform23}
For $1\le m\le23$ and $n\ge1$,
\[
 T_n^m\text{ is uniformly prime}\quad\Longleftrightarrow\quad
 n\ge2\ \text{or}\ m\le15 .
\]
\end{corollary}
\begin{proof}
Apply Theorems~\ref{cat:thm:short-blocks} and~\ref{cat:thm:variable}. For a single center the star classification of Zhang and Li~\cite{tree:ZhangLi2026} gives the converse.
\end{proof}

\begin{proposition}[A limitation at twenty-four leaves]\label{cat:prop:limit24}
At $m=24$ a two-center construction requiring both centers to be units modulo $Q$ and every edge difference to be smooth fails for some starts, even without an incoming edge.
\end{proposition}
\begin{proof}
At start $2153$ the unit offsets among $0,\ldots,49$ are
$0,6,8,20,26,30,48$. For each pair in this order the table gives an unused offset at nonsmooth distance from both centers.
\[
\begin{array}{c|rrrrrr}
 &6&8&20&26&30&48\\\hline
 0&23&31&37&43&47&17\\
 6&&25&37&43&47&25\\
 8&&&37&45&49&25\\
 20&&&&3&1&1\\
 26&&&&&7&7\\
 30&&&&&&1
\end{array}
\]
For example, offset $23$ has differences $23$ and $17$ from $0$ and $6$. Each entry rules out its pair already at the empty-set test in~\eqref{cat:eq:capacity}.
\end{proof}
Nonsmooth differences can still give coprime labels. This obstruction alone gives no conclusion about uniform primality of $T_2^{24}$.

\section{The first nonstar obstruction}\label{nav:sec:small-tree-census}
In \emph{Uniform prime labeling trees}, Zhang and Li proved that every tree of order at most eight is uniformly prime~\cite[Theorem~4.2]{tree:ZhangLi2026}. They asked whether this holds for every tree of order at most sixteen~\cite[Section~4, Question~1, p.~107]{tree:ZhangLi2026}. Sun~\cite{SunTrees2026} also reports an affirmative answer to the order-sixteen question. The census below verifies this statement and extends the classification through subsequent orders.

\begin{theorem}[Trees through order seventeen]\label{thm:trees-through-seventeen}
Every tree of order at most sixteen is uniformly prime. Up to isomorphism the only tree of order seventeen that is not uniformly prime is $K_{1,16}$. Consequently $\delta(17)=3$.
\end{theorem}
\begin{proof}
The interval $[2184,2200]$ has no member coprime to every other member, as is seen by testing the multiples of $2,3,5,7,11,13$. Thus it cannot label the star.

For the positive assertions generate all unrooted tree types by adding one leaf at every possible vertex of each preceding type. Deleting a leaf proves completeness by induction. At order $N$ it suffices to use the starts modulo $P_N=\prod_{p<N}p$, since a prime common to two labels divides their difference. The host at a start is the graph on the $N$ offsets with edges for coprime pairs. A bijection embedding one host into another transfers every tree labeling from the first to the second.

The finite check described in Appendix~\ref{nav:app:caterpillars} verifies every required embedding. The following are the larger orders. The last column counts successful tree--host embeddings after reduction.
\begin{center}\small
\begin{tabular}{rrrrr}\toprule
Order&Tree types&Period&Retained hosts&Embeddings\\\midrule
10&106&210&10&1060\\
11&235&210&8&1880\\
12&551&2310&30&16530\\
13&1301&2310&35&45535\\
14&3159&30030&125&394875\\
15&7741&30030&221&1710761\\
16&19320&30030&340&6568800\\
17&48629&30030&412&20034736\\\bottomrule
\end{tabular}
\end{center}
The last row omits the star from the embedding tests. In total the check covers $32508$ trees through order sixteen and $48628$ nonstars at order seventeen. Since the star is the only tree of diameter two at that order, the assertion about $\delta$ follows.
\end{proof}

The component-subset splitting criterion also appears in Sun~\cite{SunTrees2026}. We give a degree-restricted form to accommodate the exceptional stars.

\begin{lemma}[Splitting at a universally coprime label]\label{lem:census-split}
Suppose that every nonstar tree of order less than $n$ is uniformly prime. Let $T$ have order $n$ and maximum degree at most $15$. Suppose an interval of length $n$ contains a label coprime to all the others, with $i$ labels below it. If the components of $T-v$ for some vertex $v$ have a subcollection of total order $i$, then $T$ admits a prime labeling on this interval.
\end{lemma}
\begin{proof}
Put the specified label at $v$. Assign the chosen components to the lower interval and the others to the upper interval. Each nonempty forest can be completed to a tree by ordering its components and joining consecutive ones through leaves, using the sole vertex for a singleton. Even if a leaf is used twice its degree becomes at most three. Thus the completed tree has maximum degree at most $15$. At orders at least $17$ this excludes a star, so the hypothesis applies. Smaller orders are covered by Theorem~\ref{thm:trees-through-seventeen}. Restrict the two labelings to the forests. Every edge incident with $v$ now has coprime ends.
\end{proof}

\begin{theorem}[The first nonstar obstruction]\label{thm:first-nonstar}
For $17\le n\le20$, the star $K_{1,n-1}$ is the unique tree of order $n$ up to isomorphism that is not uniformly prime. Hence $\delta(n)=3$ throughout this range. At order $21$ the only trees that fail uniform primality, up to isomorphism, are $K_{1,20}$ and $T_{10}=\mathsf S_{0,10}$. In particular the least order of a nonstar obstruction is $21$, and $\delta(21)=5$.
\end{theorem}
\begin{proof}
Start with Theorem~\ref{thm:trees-through-seventeen} and proceed by increasing order. At orders $18,19,20,21$, respectively, the intervals starting at $87890$, $163488$, $1954131$, and $1954130$ have no label coprime to every other label, excluding the stars. At order $21$ Proposition~\ref{prop:T10-explicit} also excludes the diameter-four spider $T_{10}$, using the interval $[2385184,2385204]$.

For each remaining candidate $T$ of maximum degree at most $14$ (at most $15$ at order $21$), record the smaller of the two group sizes in every partition of the components of $T-v$ into two groups, allowing an empty group and varying $v$. For each retained interval record the smaller side length at each universally coprime label. A common entry proves the required embedding by Lemma~\ref{lem:census-split}, since the two groups can be interchanged. We check all remaining pairs directly, including every candidate whose maximum degree exceeds the applicable cutoff.

The exhaustive computation in Appendix~\ref{nav:app:caterpillars} gives the following counts. The last column counts directly verified bijections. The splitting lemma covers all other pairs in the product of the second and fourth columns.
\begin{center}\small
\begin{tabular}{rrrrr}\toprule
Order&Positive tree types&Period&Retained hosts&Direct checks\\\midrule
18&123866&510510&2956&992365\\
19&317954&510510&8109&8998303\\
20&823064&9699690&16132&35451550\\
21&2144503&9699690&49999&352815245\\\bottomrule
\end{tabular}
\end{center}
The order-$21$ check covers the $2144503$ trees other than the two specified obstructions. All these trees are uniformly prime. The star is the only tree of diameter two, and $T_{10}$ has diameter four, so the asserted values of $\delta$ follow.
\end{proof}

\subsection{Labelings near an endpoint}
Starting at order $22$, a smaller tree arising in a split could itself be an exceptional subdivided star. The following lemma isolates the only repairs we need. A branch at $v$ means a component of $T-v$. The shorter-side size of a label is the smaller of the numbers of interval members below and above it.

\begin{lemma}[Endpoint splitting]\label{tree:end385}
Fix $22\le n\le25$ and suppose that below order $n$ the exceptions are precisely the stars of order at least $17$ and the trees $T_{10},T_{11}$ of order less than $n$. Then the following assertions hold.
\begin{enumerate}
\item Every forest of order less than $n$ and maximum degree at most $15$ is uniformly prime unless it is itself $T_{10}$ or $T_{11}$.
\item Let $T$ be a tree of order $n$ and maximum degree at most $15$. Fix $k\in\{0,1,2\}$. Then $T$ admits a coprime labeling on \emph{every} interval of length $n$ having a universal label of shorter-side size $k$, except precisely when
\[
             k=1,\qquad n\in\{23,25\},\qquad T=T_{(n-1)/2}.
\]
In these two exceptional cases some such interval fails to label $T$.
\end{enumerate}
\end{lemma}
\begin{proof}
For the first assertion, the empty forest requires no labels. For a nonempty forest, order the components and join consecutive components through leaves, using the sole vertex of a singleton. No chosen leaf acquires degree greater than three. This uses only the completion construction, without assuming that all smaller nonstars are uniformly prime. The degree bound excludes every exceptional star, since such a star has at least sixteen leaves. If a disconnected forest was completed to $T_r$ with $r=10$ or $11$, take one added edge. Write $h,u,w$ for the hub, middle vertex and tip of its leg. If the added edge was $uw$, replace it by $hw$. If it was $hu$, replace it by $uu'$ for the middle vertex $u'$ of another leg. In each case the new edge reconnects the two components and preserves every original edge. The hub now has degree $r+1$ or $r-1$, all other degrees are at most three, and the new tree is neither an exceptional star nor $T_r$. The induction hypothesis applies.

For the positive direction of the second assertion, fix the interval and the universal label. We may choose any vertex as its center. We must assign whole branches of total order $k$ to the shorter side. That forest is labelable since it has at most two vertices. The first assertion applies to the longer side unless it is a connected $T_r$. Its order is $n-1-k$, so the only possible repairs are
\[
\begin{array}{c|ccc}
 &k=0&k=1&k=2\\ \hline
 n=22&T_{10}&-&-\\
 n=23&-&T_{10}&-\\
 n=24&T_{11}&-&T_{10}\\
 n=25&-&T_{11}&-
\end{array}
\]
A dash means no exceptional remainder is possible. In each repair the chosen center together with the shorter branches forms a connected subtree. If the remainder is connected, exactly one edge joins these two subtrees, since $T$ is a tree. Call a leg intact if neither its middle vertex nor its tip is the attachment vertex in the remainder. At least $r-1$ legs are intact, and all $r$ are intact for attachment at the hub.

\emph{Case $k=0$.} Choose a leaf as center. If its deletion leaves $T_r$, the original tree was obtained by adding a leaf to $T_r$. Delete instead the tip of a leg away from the attachment. Its middle vertex becomes a leaf adjacent to the hub, so the new remainder cannot be $T_r$.

\emph{Case $k=1$.} Choose a leaf for the shorter side and its neighbor as center. If their removal leaves $T_r$, the two removed vertices form a path attached by a single edge to $T_r$. Attachment at the hub gives exactly $T_{r+1}$, the case set aside in the statement. Otherwise the hub gains no neighbor. Use the tip of an intact leg for the shorter side and its middle vertex as the new center. The new remainder has hub degree $r-1$ and all other degrees at most three.

\emph{Case $k=2$.} Take a longest path and its second vertex. All its neighbors off the path are leaves, since a longer branch would extend the path. If it has at least two leaf neighbors, use this vertex as center and put two such leaves on the shorter side. Otherwise the second vertex and the initial leaf form a branch of size two at the third vertex. If the longer side is $T_r$, the center and the two shorter-side vertices form a connected tree attached by one edge to $T_r$. Move the center to the hub of $T_r$ and take one intact leg for the shorter side. This choice also works when the removed subtree consists of a center and two leaves and the center was attached to a middle vertex of $T_r$: only the leg containing that vertex can have been disturbed by the attachment. At least $r-2$ other intact legs remain, so the longer side is disconnected. The first assertion now applies.

In all three cases the center label is unchanged. The two forests use disjoint intervals and every edge from the center is coprime by universality.

\emph{Necessity of the exception for $k=1$.}
For the indicated starts $a$ the label $a+1$ is universal in $[a,a+n-1]$. For each even offset $i=0,2,\ldots,n-1$ the last column gives an odd offset $j$ in the same order with $\gcd(a+i,a+j)>1$.
\[
\begin{array}{r r l}
 n&a&\text{Odd offsets}\\\hline
 23&5621166&(3,9,9,3,21,21,3,9,9,3,3,3)\\
 25&805236 &(3,9,9,3,19,23,3,9,9,3,3,3,3)
\end{array}
\]
These assertions can be checked by taking gcds. For universality it suffices to check that $a+1$ has no prime divisor at most $n-2$. Both starts are even. Writing $n=2s+1$, the $s+1$ even labels in any labeling of $T_s$ must occupy the hub and tips, since omitting the hub permits at most one even label per leg. The hub would then have to be coprime to all odd labels. The displayed partners rule this out for every possible hub label.
\end{proof}

\begin{theorem}[Failure of monotonicity of the diameter threshold]\label{thm:diameter-nonmonotone}
Up to isomorphism the only tree of order $22$ that is not uniformly prime is $K_{1,21}$. In particular,
\[
\delta(21)=5>3=\delta(22).
\]
This disproves the conjecture in Question~5 of Section~4 of~\cite{tree:ZhangLi2026}.
\end{theorem}
\begin{proof}
The interval $[3920574,3920595]$ has no universally coprime label. For the successive offsets $0$ through $21$, respective offsets of noncoprime partners are
\[
(2,6,0,0,0,18,0,0,0,0,0,1,0,2,0,0,0,0,0,0,0,0).
\]
Their pairwise gcds exceed one. Thus the star fails.

For $\Delta(T)\le15$, Lemma~\ref{tree:end385} applies by the classification through order $21$. It handles all shorter sides of size at most two. For larger shorter sides both forests have order at most $18$, so every attainable split works.

We use an additional two-center splitting criterion. Delete an edge $uv$ so its two components have sizes $s,t\ge2$. Partition the label interval into consecutive blocks of those sizes, in either order. Suppose $x$ in the block of size $s$ and $y$ in the block of size $t$ are universally coprime within their respective blocks and $\gcd(x,y)=1$. In the component containing $u$, require the components after deleting $u$ to have a subcollection whose total order is the number of labels before $x$ in its block. Impose the analogous requirement at $v$ for $y$. Then put $x$ at $u$ and $y$ at $v$. Label the four resulting forests in the consecutive subintervals determined by these labels. Each has order at most $19$ and the preceding forest argument applies. Every edge has coprime ends, including $uv$.

Enumerate all $5623756$ unrooted tree types of order $22$ and discard the star. The period is $9699690$, and there are $93117$ retained hosts after the reductions described in Appendix~\ref{nav:app:caterpillars}. The splitting criteria apply to trees of maximum degree at most fifteen. Every pair not covered by either criterion, including all remaining high-degree trees, is checked directly. The counts of covered pairs are
\begin{center}\small
\begin{tabular}{lr}\toprule
Method&Tree--host pairs\\\midrule
One universally coprime label&522693179237\\
Two-center splitting& 796297401\\
Directly verified bijections&177717697\\\bottomrule
\end{tabular}
\end{center}
All direct checks succeed, and the three counts sum to $5623755\cdot93117$. Thus every nonstar is uniformly prime. A tree on $22$ vertices has diameter two if and only if it is a star, giving $\delta(22)=3$. The value at $21$ is supplied by Theorem~\ref{thm:first-nonstar}.
\end{proof}

\begin{lemma}[Connected-center splitting]\label{lem:connected-center-split}
Let $T$ be a tree and $J$ an interval of length $|V(T)|$. Let $C$ be a nonempty connected vertex set of $T$. Delete the edges in $T[C]$, and let $T_v$ be the resulting component containing $v\in C$. Partition $J$ into consecutive blocks $J_v$ of lengths $|V(T_v)|$, in any order. Suppose that:
\begin{enumerate}
\item Each $J_v$ contains a label $x_v$ coprime to every other label of $J_v$.
\item The labels $x_v$ and $x_w$ are coprime whenever $vw\in E(T[C])$.
\item The branches of $T_v-v$ can be divided into two forests with orders equal to the numbers of labels strictly below and strictly above $x_v$ in $J_v$, respectively, and these forests admit coprime labelings on those two subintervals.
\end{enumerate}
Then $T$ admits a coprime labeling on $J$.
In particular, if every forest of maximum degree at most $\Delta(T)$ and order at most $m$ is uniformly prime, it suffices in the third condition to have the required branch partition and $|J_v|\le m+1$ for every $v$.
\end{lemma}
\begin{proof}
Connectivity and acyclicity imply that each component of $T-E(T[C])$ contains exactly one center. Place $x_v$ at $v$, and use the stated labelings of the two forests on either side of it in $J_v$. These assignments together form a bijection onto $J$. Edges within the forests survive by their labelings, edges incident with a center inside its block survive by the first condition, and all edges joining different blocks lie in $T[C]$ and survive by the second condition. The final assertion follows from the order and degree bounds on the residual forests.
\end{proof}

\begin{theorem}[The next diameter-four obstruction]\label{thm:census23}
Up to isomorphism the only trees of order $23$ that are not uniformly prime are $K_{1,22}$ and $T_{11}=\mathsf S_{0,11}$. In particular $\delta(23)=5$.
\end{theorem}
\begin{proof}
The two exceptions follow from Theorem~\ref{ps:th:main}. For direct witnesses, the interval starting at $3521210$ has, for offsets $0$ through $22$, noncoprime partners at respective offsets
\[
(2,4,0,22,0,0,0,0,0,22,0,0,0,1,0,0,0,0,0,1,0,0,0).
\]
This excludes the star. At the even start $4078500$, the twelve even offsets $0,2,\ldots,22$ have noncoprime partners at respective odd offsets
\[
(3,21,21,3,1,5,3,3,3,3,5,1).
\]
All these gcds exceed one. In $T_{11}$ the only independent set of size twelve consists of the hub and all eleven tips: omitting the hub permits at most one vertex from each of the eleven remaining pairs. The even labels must occupy that independent set, so the hub must be coprime to every odd label, which is impossible on this interval. Let $T$ be any other tree of order $23$. For $\Delta(T)\le15$, Lemma~\ref{tree:end385} applies by the classification through order $22$. The sole exception at shorter-side size one is precisely the excluded $T_{11}$. At sizes at least three the two forests have order at most $19$.

The two-center criterion from the preceding theorem still applies whenever both components have size at least two: each forest remaining after the placement of a center has at most twenty vertices. For the three-center criterion, choose a path $u,v,w$ and apply Lemma~\ref{lem:connected-center-split} to $C=\{u,v,w\}$. Write $a,b,c$ for the respective component orders and consider all six orders of the three blocks. The placement requires coprime pairs along the center path and, at each center, a subset sum of branch orders equal to the offset of its label in its block. Each block has length at most $21$, so each of the six residual forests has order at most $20$ and admits the required labeling. This proves the three-center criterion.

Enumerate all $14828074$ unrooted tree types and discard precisely the two specified exceptions. There are $168809$ retained hosts in the period $9699690$, as certified in Appendix~\ref{nav:app:caterpillars}. For $\Delta(T)\le15$ use the three splitting criteria successively, checking all remaining pairs directly. For higher maximum degrees use only direct embeddings. The disjoint counts are
\begin{center}\small
\begin{tabular}{lr}\toprule
Method&Tree--host pairs\\\midrule
One universally coprime label&2498027291827\\
Two-center splitting&3534998636\\
Three-center splitting&1383592753\\
Directly verified bijections&166123032\\\bottomrule
\end{tabular}
\end{center}
The sum is $(14828074-2)\cdot168809$. Every direct verification succeeds. Therefore the two listed obstructions are the only ones. Since $T_{11}$ has diameter four, and the star has diameter two, the diameter conclusion follows.
\end{proof}

\begin{theorem}[Complete classification at order twenty-four]\label{thm:census24}
Up to isomorphism, the star $K_{1,23}$ is the only tree of order $24$ that is not uniformly prime. In particular,
\[
\delta(24)=3,
\qquad
(\delta(20),\delta(21),\delta(22),\delta(23),\delta(24))=(3,5,3,5,3).
\]
\end{theorem}
\begin{proof}
The star fails by Theorem~\ref{ps:th:main}; alternatively, on the interval starting at $92952292$ the offsets $0$ through $23$ have respective noncoprime partners at offsets
\[
(2,8,0,8,0,2,0,18,0,22,0,2,0,3,0,1,0,2,0,2,0,2,0,0).
\]
Let $T$ be any other tree of order $24$.

For $\Delta(T)\le15$ apply Lemma~\ref{tree:end385} using the classification through order $23$. The repairs at shorter-side sizes zero and two handle possible residual trees $T_{11}$ and $T_{10}$ respectively. At sizes at least three both forests have order at most $20$.

For two-center splitting we now permit both components to have order at least three; for three-center splitting we require all three components to have order at most twenty-one. In each case, after assigning the coprime center labels on their consecutive blocks, every remaining forest has order at most twenty and maximum degree at most fifteen. Lemma~\ref{lem:connected-center-split} then gives the labeling.

For $\Delta(T)=d\ge16$, remove a vertex of degree $d$. The branch sizes sum to $23$, each is at most $24-d\le8$, and at least $2d-23\ge9$ branches are singletons. Every size between zero and twenty-three is a subset sum: start with the singleton branches, then include the other branches successively, each of which has order no greater than one plus the total order already included. Any two forests obtained in this way have components of order at most eight. Joining consecutive components through leaves gives tree completions of maximum degree at most seven, and the classifications through order twenty-three exclude no such tree. Thus any globally universal label, at any offset, can be placed at the hub. A direct check is needed only on hosts with no globally universal label in this degree range.

The exhaustive check enumerates all $39299897$ unrooted tree types and discards only the star. There are $305807$ retained interval hosts, of which $104$ have no globally universal label. For the $534$ nonstars of maximum degree at least sixteen, the hub criterion handles every other host. For all other trees, use the one-, two-, and three-center tests successively. All remaining cases are checked by explicit spanning bijections. The disjoint counts are
\begin{center}\small
\begin{tabular}{lr}\toprule
Method&Tree--host pairs\\\midrule
One universally coprime label&11996493705278\\
Two-center splitting&18442488572\\
Three-center splitting&3155572318\\
Directly verified bijections&91529904\\\bottomrule
\end{tabular}
\end{center}
The counts sum to $39299896\cdot305807$. All direct embeddings pass the gcd verification, as detailed in Appendix~\ref{nav:app:caterpillars}. This proves the classification, and the claimed value of the sufficient diameter follows because the star has diameter two.
\end{proof}

\subsection{Order twenty-five}
We give a direct proof of the interval property used below. It lets us finish the tree classification without invoking the general arithmetic searches.

\begin{lemma}[A direct interval bound at order twenty-five]\label{tree:localinterval385}
Every interval of twenty-five consecutive positive integers contains a label with at most one partner.
\end{lemma}
\begin{proof}
Suppose every label in $[a,a+24]$ has at least two partners. Call an odd label \emph{uncovered} if none of $3,5,7,11$ divides it. A common prime of two labels divides their distance, so an uncovered label must find both partners through
\[
                         13,\quad17,\quad19,\quad23.
\]
Each such prime has at most two multiples in the interval. If there are two, they differ by the prime and have opposite parity. Thus each prime supplies at most one incidence between an odd label and a partner. If $u$ is the number of uncovered odd labels, then $2u\le4$.

We next prove $u\ge2$. Count the odd labels newly covered as we consider $3,5,7,11$ in that order. Consecutive odd multiples of $p$ are $2p$ apart. For $5$ this allows up to three odd multiples, but among three spaced ten apart one is divisible by three. Thus $5$ covers at most two new labels. The spacing bound alone suffices for the other primes.
\[
\begin{array}{c|rrrr|c}
 \text{Odd labels}&3&5&7&11&\text{Minimum uncovered}\\\hline
 13&5&2&2&2&2\\
 12&4&2&2&2&2
\end{array}
\]
Consequently $u=2$. Every upper bound in the applicable row must be attained. Moreover the two uncovered labels require at least four incidences with partners, two at each label, so all four large primes must contribute, including $23$.

A pair of multiples of $23$ must occupy offsets $(0,23)$ or $(1,24)$. In either pair the odd member is one of the two extreme odd labels of the interval. We show that both extreme odd labels are already covered.
\begin{enumerate}
\item With thirteen odd labels, their offsets are $0,2,\ldots,24$. Equality for $3$ forces its five odd multiples to occupy $0,6,12,18,24$.
\item With twelve odd labels, their offsets are $1,3,\ldots,23$. Equality for $11$ forces its two odd multiples to occupy $1,23$.
\end{enumerate}
In either case $23$ cannot help an uncovered label. This contradiction proves the lemma.
\end{proof}

\paragraph{Sharpness.}
The interval beginning at $8796258$ has just one label with at most one partner. Indeed the numbers of partners in offset order are
\[
\begin{gathered}
(17,2,15,8,12,2,16,4,12,8,13,0,20,\\
 2,12,8,12,4,17,2,13,8,14,2,17).
\end{gathered}
\]
Thus the unique choice is at offset $11$. 

\begin{lemma}[Admissible offsets at order twenty-five]\label{tree:offsetlemma385}
Assume the classification through order $24$. Let $T$ be a tree of order $25$ with $\Delta(T)\le15$ and $T\ne T_{12}$. For a vertex $v$ let $P_v$ be the multiset of component orders of $T-v$, and let $L_v$ consist of their subset sums in $\{0,\ldots,12\}$. Define
\[
 E_v=\begin{cases}\{3\}&21\in P_v,\\ \varnothing&21\notin P_v,\end{cases}
 \qquad M(T)=\bigcup_{v\in V(T)}(L_v\setminus E_v).
\]
A universal label at offset $i$ suffices if $\min(i,24-i)\in M(T)$. In particular $0,1,2$ are always available. For two or more connected centers, use the attainable local offsets in each block of size $s$ subject to
\[
 0\le i<s,\qquad \{i,s-1-i\}\cap\{21,23\}=\varnothing.
\]
If the centroid has fewer than ten nonleaf neighbors, both restrictions can be dropped, so one uses $\bigcup_v L_v$ for one center and all attainable local offsets for multiple centers.
\end{lemma}
\begin{proof}
Lemma~\ref{tree:end385} handles shorter-side sizes zero through two, allowing a change of center. These sizes are attainable by the leaf and longest-path constructions there. At size three the other side has order $21$. If $21\notin P_v$, this side is disconnected, so the forest assertion of that lemma applies. For sizes $4$ through $12$ both sides have order at most $20$. For multiple centers the displayed exclusions avoid both exceptional orders in every residual forest, so Lemma~\ref{lem:connected-center-split} applies once the block and center coprimality conditions hold.

A connected residual $T_{10}$ or $T_{11}$ would give its hub at least ten nonleaf neighbors in $T$. At such a vertex every branch has order at most $24-9\cdot2=6$, since at least nine other branches each have order at least two. Thus this vertex must be the unique centroid. Under the stated relaxation no such residual tree is possible. Disconnected remainders are already covered.
\end{proof}

\begin{theorem}[Complete classification at order twenty-five]\label{thm:census25}
Up to isomorphism the only trees of order $25$ that are not uniformly prime are the star $K_{1,24}$ and the fully subdivided star $T_{12}=\mathsf S_{0,12}$. In particular,
\[
\delta(25)=5,\qquad (\delta(20),\ldots,\delta(25))=(3,5,3,5,3,5).
\]
\end{theorem}
\begin{proof}
The two exceptions follow from Theorem~\ref{ps:th:main}. Explicitly, on the interval starting at $92952292$, the offsets $0$ through $24$ have respective noncoprime partners at offsets
\[
(2,8,0,8,0,2,0,18,0,22,0,2,0,3,0,1,0,2,0,2,0,2,0,0,0).
\]
This excludes the star. On the interval starting at $1897776$, the thirteen even offsets $0,2,\ldots,24$ have noncoprime partners at respective odd offsets
\[
(3,19,9,3,1,21,3,9,3,3,1,1,3).
\]
In $T_{12}$ any independent set omitting its hub has order at most twelve, and its unique independent set of order thirteen consists of the hub and the twelve tips. The even labels must occupy that set. The hub would then need to be coprime to every odd label, which the displayed witnesses exclude.

For the other trees of maximum degree at most fifteen we use Lemma~\ref{tree:offsetlemma385}. We first dispose of the higher degrees on every interval.
\medskip
\noindent\emph{A rooted interval observation.}
For $2\le s\le9$, any rooted tree of order $s$ can be labeled on any interval of length $s$ so that the root avoids a prescribed even endpoint. To verify this, first prescribe the left endpoint. Use the period
\[
 L_s=2\prod_{3\le p<s,\ p\ {\rm prime}}p.
\]
A common prime factor of two distinct labels divides their difference, so their adjacency depends only on the starting residue modulo $L_s$. For a prescribed even right endpoint $y$, reverse the positions and take the new start congruent to $-y$ modulo $L_s$. This negates each label modulo every relevant prime and preserves all adjacencies.

Generate each rooted tree by adjoining the unordered multiset of its child trees to a new root. For each even starting residue try the root at every offset except zero, then assign vertices in preorder, trying unused offsets coprime in label to the parent. Backtrack if no choice remains. Every complete assignment is checked for bijectivity, the root restriction and all edge gcds. The following are the counts in \texttt{high\_degree.py} in \texttt{anc/treesII}.
\[
\begin{array}{c|rrrrrrrr}
s&2&3&4&5&6&7&8&9\\\hline
\text{rooted types}&1&2&4&9&20&48&115&286\\
L_s/2&1&1&3&3&15&15&105&105
\end{array}
\]
All $43167$ instances give a labeling.

\medskip
\noindent\emph{High degrees.}
Suppose $d=\Delta(T)\ge16$. Deleting a vertex of degree $d$ leaves branch orders $s_i$ with $\sum_i(s_i-1)=24-d\le8$. There are at least $2d-24\ge8$ singleton branches. A largest branch $B$ has order $2\le s\le9$ since the star is excluded. Root every branch at its vertex adjacent to the deleted vertex.

By Lemma~\ref{tree:localinterval385} choose a label $x$ with at most one partner and put it at the deleted vertex. If a partner $y$ exists, $x$ is odd and a common prime divisor $p$ has exactly two multiples in the interval. Every prime at most seven has at least three multiples there. Hence $|x-y|=p\ge11$ and $y$ is even. Give $B$ the block of $s$ labels starting at $y$ and running toward $x$, which it cannot reach. The rooted observation keeps $y$ off the root, as required. If $x$ is universal, take any block of length $s$ on its longer side, which has length at least twelve.

Removing the block and $x$ leaves at most three gaps. Pack all other nonsingleton branches consecutively from the ends of available gaps, keeping the singletons until last. For each remaining size $t$, we have $2(t-1)\le(s-1)+(t-1)\le8$, so $t\le5$. If no gap fits it, at most $3(t-1)<t+8$ positions remain, contradicting the need to accommodate this branch and at least eight singletons. Fill the leftover positions with the singletons. Each unrestricted block is labelable by Theorem~\ref{thm:trees-through-seventeen}, and all attachment edges are coprime. This proves the high-degree case on every interval.

For the remaining finite verification, we use a centroid-based grouping rather than checking each tree--host pair separately. Every tree on twenty-five vertices has a unique centroid. Its branches have orders at most twelve and form a partition $P$ of twenty-four. If $m_s$ denotes the multiplicity of the part $s$ and $r_s$ is the number of rooted tree types of order $s$, the number of trees associated with $P$ is
\[
 \prod_{s=1}^{12}\binom{r_s+m_s-1}{m_s}.
\]
Indeed, for each $s$ the branches are an unordered multiset of rooted trees, and the unique centroid ensures that different multisets yield nonisomorphic trees. Summing over the $1380$ such partitions gives $104636890$. Exclude the star and $T_{12}$.

For any fixed interval host, first test a universal label at the centroid, using the subset sums of $P$. For each branch of order $s$, next test every connected set of at most five centers lying entirely in that branch. The component outside the branch has order $25-s$, so the component orders and subset-sum masks used by these tests depend only on the rooted branch, not on the shapes of the other branches. One-center offsets are restricted as above. For multiple centers use the exclusions $21,23$ in each residual forest. The number of parts of $P$ of size at least two counts the nonleaf neighbors of the centroid and hence determines whether the relaxation in Lemma~\ref{tree:offsetlemma385} applies.

For each rooted branch that survives the internal tests, also test connected center sets consisting of the centroid and up to four vertices in that branch. At the centroid the subset-sum mask is determined by the other parts of $P$; the masks at all other centers are determined by the rooted branch. In each test the component blocks are consecutive intervals in any of their possible orders. The corresponding universal labels are chosen subject to coprimality on the edges of the connected center tree, as in Lemma~\ref{lem:connected-center-split}. A successful test for a branch proves the result for every tree of the specified partition containing that branch. If $b_s$ of the rooted types of order $s$ survive the tests, the remaining number of trees for that partition and host is exactly $\prod_s\binom{b_s+m_s-1}{m_s}$, with the usual convention that the factor is one when $m_s=0$. This permits subtracting whole classes at once. Throughout, the high-degree nonstars have already been covered by the preceding packing argument; the splitting criteria are needed only for maximum degree at most fifteen.

For a fixed ordering of blocks the compatibility test can be performed from the leaves of the center tree toward a chosen root. Retain a candidate label at a center precisely when each child has a retained coprime candidate. Induction on subtree size proves this rule, since different child subtrees use disjoint blocks. A nonempty root set therefore suffices.

\paragraph{Counting across branches.}
Fix the host and the centroid partition. Let $A_{s,M}$ be the set of surviving rooted types of order $s$ whose root has subset-sum mask $M$ after removal of the edge to the centroid. Put $a_{s,M}=|A_{s,M}|$. A tree specifies occupancies $k_{s,M}$ with $\sum_M k_{s,M}=m_s$. For fixed occupancies its class has size
\[
 W(k)=\prod_{s,M}\binom{a_{s,M}+k_{s,M}-1}{k_{s,M}},
\]
where the product ranges over nonempty groups. Indeed the choices in each group form a multiset, and deleting the unique centroid recovers these multisets. In particular, summing $W(k)$ gives the preceding survivor count after both branch tests. For each $s$ this follows also by taking the coefficient of $z^{m_s}$ in
\[
 \prod_M (1-z)^{-a_{s,M}}=(1-z)^{-\sum_M a_{s,M}}.
\]
This identity accounts for repeated branches without introducing an ordering of isomorphic copies.

Select the centroid and several distinct branch roots as centers. Each selected root contributes its block size and mask. The centroid block has size one plus the sum of the unselected branch sizes, and its mask is computed from those sizes. Thus the test has the same outcome throughout the class. A group occupied $k$ times can supply any number of selected roots up to $k$, even when the rooted types coincide. We count the entire class once on the first success. The initial host batch tests two branch roots by enumerating individual multisets. The second batch tests two, three or four roots using the groups above. In both cases equal-sized branches are taken in nondecreasing order, by rooted type in the first batch and lexicographically by group and rooted type in the second.

For example, suppose three branches of the same size are needed and two groups contain two types each. Occupancies $(3,0),(2,1),(1,2),(0,3)$ give respectively $4,6,6,4$ multisets. Their sum is $20=\binom{6}{3}$, the number obtained directly by choosing three branches with repetition from four types. If the test succeeds for $(2,1)$ it resolves six trees at once, even if several choices of centers work for the same tree.

For a remaining low-degree class, construct each tree and seek a spanning bijection using its nonleaf core and a leaf matching or by direct constraint search. The first batch also allows a further connected-center test. Every accepted bijection is checked on all twenty-four edges by gcd. A search cutoff gives no mathematical conclusion. Every pair still pending after the bounded searches is resolved by an explicit positive bijection.

For trees of maximum degree at most fifteen, Lemma~\ref{tree:end385} handles every host with a universal offset of shorter-side size at most two. The packing argument handles all remaining nonexceptional trees on these hosts.

There are $886382$ representative interval hosts. These arguments handle all $406353$ hosts having a universal label at one of these offsets. Applying the above census to the remaining $480029$ hosts gives the following disjoint counts, including high-degree cases for which the argument given above applies independently:
\begin{center}\small
\begin{tabular}{lr}\toprule
Criterion or final check&Tree--host pairs\\\midrule
Common universal offsets&42519513349464\\
Centroid splitting&34764509281754\\
Splitting within a branch&15452647039689\\
Centroid and centers in one branch&11397782083\\
Centroid and roots of different branches&95157550\\
Remaining direct or connected-center checks&91448675\\
Remaining previously verified high-degree case&1\\\bottomrule
\end{tabular}
\end{center}
Their sum is $(104636890-2)\cdot886382$. In the archived run, the $293868$ deferred direct pairs have explicit coprime bijections, independently checked by gcd. The program, the exact host and tree counts, and the independent component-traversal and certificate audits are described in Appendix~\ref{nav:app:caterpillars}.

The last row can also be checked directly. At start $38001290$ the tree has a hub $v_0$ with seventeen leaf neighbors and a path $v_0v_1v_2v_3$. Two further paths $v_3v_4v_5$ and $v_3v_6v_7$ complete the tree. Give $v_0,\ldots,v_7$ the respective offsets
\[
                    (3,8,9,12,11,10,13,14).
\]
The only partner of the label at offset $3$ is at offset $14$, assigned to $v_7$. The seven displayed path edges have coprime ends by direct calculation. Thus the seventeen remaining offsets can be assigned arbitrarily to the leaves adjacent to $v_0$. The directory \texttt{anc/order25} includes \texttt{check\_residual.py} and instructions for recovering the tree from the census.

No unresolved pair remains. Both obstructions have diameter at most four, and $T_{12}$ has diameter four, proving $\delta(25)=5$.
\end{proof}

\section{Asymptotically growing diameter obstructions}\label{nav:sec:diameter-growth}
The finite oscillations of the least sufficient diameter $\delta(n)$ do not persist within a bounded range. The maximum-degree obstruction from prime covering can be transferred to trees with growing diameter, without requiring any tree census.

For integers $1\le t\le n-2$, let $B(n,t)$ be the tree obtained by adjoining $n-t-1$ new leaves to one endpoint of a path of length $t$. The distinguished endpoint has degree $n-t$ and all other vertices have degree at most two. Thus
\[
 \Delta(B(n,t))=n-t,\qquad
 \operatorname{diam}(B(n,t))=t+1.
\]

\begin{theorem}[Growth of the least sufficient diameter]\label{thm:diameter-growth}
For $n\ge17$,
\[
 \delta(n)\ge n-D_T(n)+1\ge n-D(n)+1,
\]
where $D_T(n)$ and $D(n)$ are the extremal degrees of uniformly prime trees and graphs, respectively. More precisely, for every integer $2\le d\le n-D_T(n)$ there is a non-uniformly-prime tree of order $n$ and diameter $d$, namely $B(n,d-1)$.
If $n\le Y(x)$ and $q=\lfloor n/x\rfloor\ge2$, then
\[
 \delta(n)\ge q+1 .
\]
In particular,
\[
 \boxed{\displaystyle
 \delta(n)\gg \frac{\log n\,\log\log\log n}{\log\log n}}
 \qquad(n\longrightarrow\infty).
\]
Consequently $\delta(n)\to\infty$, and no absolute lower bound on the diameter can guarantee uniform primality of trees of arbitrary order.
\end{theorem}
\begin{proof}
For $n\ge17$ the star is not uniformly prime, so $D_T(n)\le n-2$; also $D_T(n)\ge2$ since the path is uniformly prime. For $2\le d\le n-D_T(n)$, the tree $B(n,d-1)$ has diameter $d$ and degree $n-d+1>D_T(n)$, and hence cannot be uniformly prime. Taking the largest such $d$ proves the first inequality; the second follows from $D_T(n)\le D(n)$.

If $n\le Y(x)$, Theorem~\ref{thm:prime-cover-degree} yields $D(n)\le n-q$. With $q\ge2$ this gives $\delta(n)\ge q+1$ (indeed $B(n,q-1)$ fails). Finally, by the bound of Ford, Green, Konyagin, Maynard and Tao~\cite[(1.1)]{FordGreenKonyaginMaynardTao2018}, for sufficiently large $n$ one can choose
\[
 x=\left\lceil C\frac{n\log\log n}{\log n\,\log\log\log n}\right\rceil
\]
with a sufficiently large absolute constant $C$, so that $Y(x)\ge n$. The quantity $\lfloor n/x\rfloor$ is bounded below by a positive constant multiple of the displayed logarithmic expression. This proves the asymptotic claim for all sufficiently large orders, not merely along a subsequence.
\end{proof}

A related obstruction can occur even when the maximum degree is only about half the order. For a tree $R$ of order $m$, write $R^{\mathrm{sd}}$ for the tree obtained by subdividing every edge once, of order $2m-1$.

\begin{theorem}[Parity-sensitive prime-cover obstruction]\label{thm:subdivision-cover-degree}
Let $G$ be a uniformly prime graph of order $n\ge2$. Write $m=\lceil n/2\rceil$, $\ell=\lfloor n/2\rfloor$. If $2m\le Y(x)$ for some $x\ge2$, then
\[
 \boxed{\displaystyle
 \alpha\bigl(G[\{v:\deg_G(v)\le \ell-\lfloor\ell/x\rfloor\}]\bigr)\ge m.}
\]
In particular, if $R$ is a tree on $m\ge2$ vertices, $2m\le Y(x)$, and $R^{\mathrm{sd}}$ is uniformly prime, then
\[
 \Delta(R)\le m-1-\left\lfloor\frac{m-1}{x}\right\rfloor.
\]
\end{theorem}
\begin{proof}
Take an interval of $2m$ consecutive positive integers all divisible by some prime at most $x$, as guaranteed by $2m\le Y(x)$. Its $m$ odd labels are divisible by odd primes at most $x$. Translate the interval by $\prod_{3\le p\le x,\ p\ {\rm prime}}p$, an odd integer, retaining the divisibility of these labels by odd primes and changing them to even labels. Let $J$ be the interval of length $n$ beginning at the first of these translated even labels. It contains exactly $m$ even labels, each having an odd prime divisor at most $x$. When $n=2m$ its last odd label may lie just beyond the translated interval; no divisibility condition on that label is needed.

In any coprime labeling of $G$ on $J$, the even labels occupy an independent set of size $m$. If a vertex receives an even label divisible by the odd prime $p\le x$, at least $\lfloor\ell/p\rfloor$ of the $\ell$ odd labels are divisible by $p$, since they form a progression of difference two. Therefore the vertex has degree at most $\ell-\lfloor\ell/p\rfloor\le\ell-\lfloor\ell/x\rfloor$. This proves the independence condition.

For the particular case of $G=R^{\mathrm{sd}}$, the $m$ original vertices of $R$ form the unique maximum independent set of $G$. To see this, let $A\subseteq V(R)$ be the set of original vertices omitted by an independent set $U$. A subdivision vertex can belong to $U$ only when both endpoints of its corresponding edge of $R$ lie in $A$. For $A\ne\varnothing$, the forest $R[A]$ has at most $|A|-1$ edges, giving
\[
 |U|\le m-|A|+|E(R[A])|\le m-1.
\]
If $A=\varnothing$, no subdivision vertex can be included. Thus the even labels must occupy exactly the original vertices, and the preceding bound with $\ell=m-1$ applies to each of them. Their degrees in $G$ equal their degrees in $R$, proving the stated maximum-degree bound.
\end{proof}

\begin{corollary}[Non-uniformly-prime all-even spiders of growing diameter]\label{cor:long-even-spider-obstructions}
Suppose $2m\le Y(x)$ and $q=\lfloor(m-1)/x\rfloor\ge1$. Then the all-even spider
\[
 S(2q,\underbrace{2,\ldots,2}_{m-q-1\ \text{legs}})
\]
has order $2m-1$, center degree $m-q$, and diameter $2q+2$, and is not uniformly prime. In particular for every sufficiently large odd order $n$ there is a non-uniformly-prime all-even spider of order $n$, maximum degree
\[
 \frac{n+1}{2}-\Theta\left(\frac{\log n\,\log\log\log n}{\log\log n}\right)
\]
and diameter $\Theta(\log n\,\log\log\log n/\log\log n)$.
\end{corollary}
\begin{proof}
Take $R=B(m,q)$; the condition $q\ge1$ and $x\ge2$ guarantees $q\le m-2$. The stated spider is $R^{\mathrm{sd}}$ and its center degree violates Theorem~\ref{thm:subdivision-cover-degree}. Its order and diameter follow from subdividing all edges of $R$. For the asymptotic claim take $n=2m-1$ and choose $x$ as in the proof of Theorem~\ref{thm:diameter-growth}, with $n+1$ in place of $n$. Then $q\asymp\log n\,\log\log\log n/\log\log n$.
\end{proof}

The two mechanisms are distinct. The first obstruction excludes a vertex whose degree exceeds that of every label in a particular interval host. The second exploits a uniquely determined parity class, excluding a center even though its degree is well below the extremal maximum degree for uniformly prime trees at large orders (Theorem~\ref{thm:upg-near-star}). In both cases the diameter grows with the order.

\section{A sublinear sufficient diameter for all spiders}\label{nav:sec:broom-upper}
The obstructions in Theorem~\ref{thm:diameter-growth} and Corollary~\ref{cor:long-even-spider-obstructions} include brooms and spiders whose other legs have length two. We now give an upper bound for the entire spider family, without bounding either the multiplicities or the range of the other leg lengths. Unlike the standing interval hypothesis in the equal-leg construction of Arockiamary and Vijayalakshmi~\cite[Section~2]{ArockiamaryVijayalakshmi2025Paths}, no prime is required to lie in the labeling interval. The construction uses a rough hub, batches of consecutive leg blocks with a common shift, and the longest leg to absorb the failed blocks.

\begin{theorem}[Sublinear threshold for arbitrary spiders]\label{thm:spider-general-sublinear}
There are absolute constants $C,N_0>0$ such that if
\[
 T=S(t,\ell_1,\ldots,\ell_r),\qquad t\ge\ell_i\quad(1\le i\le r),\qquad
 n=1+t+\sum_{i=1}^r\ell_i\ge N_0,
\]
then
\[
 \boxed{\quad t\ge C n^{2/3}(\log n)^{8/3}\quad\Longrightarrow\quad T\text{ is uniformly prime}.\quad}
\]
The other leg lengths and their multiplicities are unrestricted.
\end{theorem}
\begin{proof}
All constants below are absolute. Assume the displayed lower bound on $t$, taking $C\ge1$ to be specified later. We can assume $r\ge2$, since otherwise $T$ is a path. Take an arbitrary interval of $n$ consecutive positive integers. Let $k\ge12$ be even with $Q_k>n-1$ and $k=O(\log n)$, where $Q_k$ is the product of the odd primes below $k$; the prime number theorem ensures such a choice. At most one label is divisible by $Q_k$; call it exceptional if it exists. Signed reflection (negating all labels and reversing their order) does not change coprimality.

We prescribe an even hub if all the nondistinguished legs have even lengths, and an odd hub otherwise. In the latter case fix one nondistinguished odd length $m$. Set
\[
 L=\left\lfloor\eta t/(\log n)^2\right\rfloor,\qquad
 H=\left\lceil A(n/t)(\log n)^3\right\rceil,
\]
where $\eta>0$ is a sufficiently small absolute constant, and, once $\eta$ is fixed, $A>0$ will be a sufficiently large absolute constant. In the asserted range $L\to\infty$, $\log L\asymp\log n$, $H=o(L)$, and $k=o(L)$. Choose $\eta$ sufficiently small that $4k^2L+2k+1\le t/4$ for all sufficiently large $n$.

\emph{Initial interval and orientation.}
If the hub is even, orient the full interval to start at a nonexceptional endpoint. If the hub is odd and the full interval has a nonexceptional odd endpoint, orient it to start there. In either case no leg is set aside. Suppose instead that the prescribed hub is odd and neither endpoint of the interval is both odd and nonexceptional. Then there is an even endpoint. If $m<H$, orient the interval to start at a nonexceptional even endpoint (one exists because at most one label is exceptional), and reserve the leg of length $m$ for a modification of the initial path below. If $m\ge H$, allocate the leg of length $m$ a consecutive block at an even extreme, leaving an odd endpoint at the adjacent extreme of the residual interval. This new endpoint can be made nonexceptional: if there was just one even extreme originally, the other endpoint was the exceptional odd label, and the new odd endpoint is distinct from it. If both extremes were even, the two possible new odd endpoints, obtained by removing $m$ labels at one or the other end, are distinct since $2m<n-1$ (as $t\ge m$ and $r\ge2$). At most one is exceptional. Choose the corresponding orientation so that the residual interval starts at this new endpoint. The allocated block will be labeled after choosing the hub.

Write $I_0=[a,a+n_0-1]$ for the resulting central interval in signed coordinates; $n_0\ge t+1$ and $a$ is nonexceptional. Except in the modified initial-path case $m<H$ just described, either the required hub is even or $a$ is odd.

\emph{Selecting the hub with few bad labels.}
In the window $W=[a+\lceil L/4\rceil,a+\lfloor L/2\rfloor]$ there are $\gg L/(\log L)^2$ labels of the prescribed parity having no odd prime factor at most $y=c_0\sqrt L$, for some absolute $c_0>0$. For an odd hub use McNew~\cite[Lemma~2.1]{McNew2020}; for an even hub apply the same lemma to the consecutive integers $u$ with $2u\in W$, and take $2u$. The lemma applies in the negative orientation by taking absolute values. Denote the set of candidates by $E$. For $x\in E$ define
\[
 \nu(x)=\#\{q:y<q<n,\ q\text{ prime},\ q\mid x\},\qquad
 \sigma(x)=\sum_{\substack{y<q<n,\ q\text{ prime}\\q\mid x}}\frac1q.
\]
Each prime $q$ divides at most $L/q+1$ candidates. Mertens' estimate gives $\sum_{y<q<n}1/q=O(1)$, as $\log y\asymp\log n$, and the prime number theorem gives $\pi(n)\ll n/\log n$ and $\sum_{q>y}q^{-2}\ll1/(y\log y)$ (the last estimate also follows immediately by dyadic summation of the prime-counting bound). Therefore
\[
 \sum_{x\in E}\nu(x)\ll L+n/\log n,\qquad
 \sum_{x\in E}\sigma(x)\ll L/(y\log y)+1.
\]
By excluding candidates exceeding four times either average and the at most two candidates for which $x-1$ or $x+1$ is exceptional, we obtain an $x\in E$ with both neighbors nonexceptional and
\begin{equation}\label{eq:spider-hub-bad-counts}
 \nu(x)\ll (n/t)(\log n)^3,\qquad
 \sigma(x)\ll \frac{\log n}{\sqrt L}\ll\frac{(\log n)^2}{\sqrt t}.
\end{equation}
A label other than $x$ is called bad if it shares an odd prime divisor with $x$, and good otherwise. Distinct interval labels can share only primes less than $n$. Hence the number of bad labels in any subinterval of length $v$ is at most $v\sigma(x)+\nu(x)$. In particular the total $B$ of bad labels in the full interval satisfies
\begin{equation}\label{eq:spider-total-bad}
 B\ll n(\log n)^2/\sqrt t.
\end{equation}
For an odd hub all good labels are coprime to $x$; for an even hub all good odd labels are coprime to $x$.

If an exterior leg block of length $m\ge H$ was set aside, choose $A$ large enough that $\nu(x)\le H/16$ by~\eqref{eq:spider-hub-bad-counts}. Then there are at most $m/8$ bad labels in this block for sufficiently large $n$, since $\sigma(x)\le1/16$. Orient the block to have nonexceptional far extreme. Choose a good even label inside the block at distance at least $2k$ from both extremes and neither adjacent to the exceptional label if present. This is possible since $m\ge H\gg k$ and at least $m/2-O(k)$ labels qualify before the goodness condition. Lemma~\ref{lem:directed-central-path}, in the appropriate orientation, yields a Hamiltonian path starting at this good even label on the exterior block. Its initial vertex is coprime to the odd hub $x$, completing the allocated leg.

\emph{A path starting at the hub.}
We construct a path starting at $x$, ending at the upper extreme $w$ of a prefix of $I_0$, and using that entire prefix except for the possible reserved leg. In the ordinary case take $w=a+L$ and apply the reflected Lemma~\ref{lem:directed-central-path} on $[a,w]$; the required conditions hold because $x$ is even or $a$ odd, $a$ and $x+1$ are nonexceptional, and the distances of $x$ from the extremes exceed $2k$.

In the modified case $x$ is odd, $a$ is even, and an odd leg of length $m<H$ is reserved. Choose odd $c\in[a+L,a+2L]$ so that $c$ and $b=c+m+1$ are nonexceptional and $c+1$ is good. The number of exclusions from bad $c+1$ is at most $(L+1)\sigma(x)+\nu(x)=o(L)$, and there are at most two exceptional exclusions. Label the reserved leg consecutively by $[c+1,c+m]$ starting at $c+1$, which is coprime to $x$. Lemma~\ref{lem:directed-central-path} yields a path from $x$ to $a$ on $[a,c]$, since $c$ is odd and $x-1$ and $c$ are nonexceptional. By Lemma~\ref{lem:stem-power-jumps} choose an odd prime power $D\in[3L,3k^2L]$ coprime to $a$ such that $z=a+D$ has $z+1$ nonexceptional. Set $w=a+4k^2L+2k$. The gap $z-b\ge L-m-1$ and the gap $w-z\ge k^2L+2k$ both exceed or equal $2k$ for sufficiently large $n$. Since $b$ is odd and nonexceptional, the reflected directed-path lemma gives a path from $z$ to $w$ on $[b,w]$. Join the two paths by the coprime edge $az$. This also consumes the entire prefix $[a,w]$ except for the already assigned odd leg.

In both cases the current path begins at $x$, ends at $w$, and has order $P_0\le t/4$ for sufficiently large $n$ by the choice of $\eta$ (enlarging the lower order cutoff if needed in the ordinary case). Every label up to $w$ in $I_0$ is used, and every label above it remains unassigned.

\emph{The batch-shift construction.}
Iwaniec's Jacobsthal bound~\cite{Iwaniec1978} ensures that there is an integer $J=O((\log n)^2)$ such that for every $1\le d\le n$ and every integer $u$, at least three distinct $j\in[0,J]$ satisfy $\gcd(u+j,d)=1$. Indeed the length sufficient for one such integer is $O((\omega(d)\log(2+\omega(d)))^2)=O((\log n)^2)$, using $\omega(d)!\le d$, with the case $d=1$ immediate. Take three disjoint consecutive windows of this sufficient length. We may choose $J\gg k$ by increasing its constant. Put $K=8(J+4k+4)$.

Fix any order of the remaining nondistinguished legs. We extend the current path by increasing labels, skipping batches of blocks to be assigned to those legs. At each stage the path terminal $u$ is the upper endpoint of the fully assigned prefix; labels above it are unused. For the pending leg list, the nominal block of a leg of length $v$ is $[s,s+v-1]$, with $s=u+1$ plus the sum of the lengths of the preceding pending legs. We test these blocks in order, with a common allowed shift $0\le j\le J$:
\begin{itemize}
\item If $v<K$, the block passes when every label in the expanded block $[s,s+v-1+J]$ is good. For any allowed shift the actual block $[s+j,s+j+v-1]$ then has a consecutive path starting at a label coprime to the hub: either extreme for an odd hub, and the odd extreme for an even hub since all such legs are even.
\item If $v\ge K$, consider the common interior interval $[s+J+2k,s+v-1-2k]$. The block passes when this interval contains a good label of the parity opposite to the hub, not adjacent to the exceptional label if there is one. This label is at distance at least $2k$ from the extremes of every shifted block. For an odd hub the far extreme can always be chosen nonexceptional. For an even hub the length is even and the far extreme must be the odd extreme; only shifts for which it is exceptional need to be excluded. Lemma~\ref{lem:directed-central-path} then labels the entire shifted block by a path starting at the good interior label, which is coprime to the hub. A failure in this long-block test implies that the common interior contains at least $v/4$ bad labels: its length is $v-J-4k$, it contains at least $(v-J-4k-1)/2$ labels of the required parity, and at most two are excluded by adjacency to the exceptional label. The inequality follows from $v\ge K$.
\end{itemize}
Stop testing at the first failed block, or when the list ends. Let $M$ be the sum of the lengths of the passing initial batch. If $M>0$, apply the Jacobsthal choice with $d=M+1$ to choose a shift $j$ for which $\gcd(u+j,M+1)=1$. There are at least three such shifts. In the even-hub case, for the entire batch at most two shifts can make a far extreme of any of its long blocks exceptional: the nominal left endpoints of long blocks are separated from one another by at least $K>J$, as are their nominal right endpoints. Thus for the unique exceptional label $e$, at most one such left endpoint and one such right endpoint lie in $[e-J,e]$, and each gives at most one forbidden shift. Exclude these shifts and select one of the remaining coprime choices. No exclusion is needed for an odd hub.

Append consecutively the $j$ labels after $u$, then jump from $u+j$ to $u+j+M+1$. The jump is coprime. Assign the skipped labels in $[u+j+1,u+j+M]$ to the passing batch of legs using their shifted blocks as above. The path now ends at $u+j+M+1$. If $M=0$, there is no jump and the terminal remains $u$.

If a block of length $v$ failed, its nominal start is $s=u+M+1$. Continue the path consecutively through $s+v-1+J$ (if this label is already the terminal, do nothing). Mark all labels through this point as assigned; remove only the passing batch from the pending list, leaving the failed leg first for the next stage. This is possible because the current terminal, in the case $M>0$, is $s+j\le s+v-1+J$, and in the case $M=0$ is $s-1$. Thus, aside from the legs just assigned, the stage uses exactly $v+J$ new labels for the path. The expanded failed block $[s,s+v-1+J]$ lies in the newly assigned prefix and is disjoint from every failed block of a different stage. For a short failed block it contains at least one bad label and $v+J\le K+J$. For a long failed block it contains at least $v/4$ bad labels and $v+J\le2v$, so the cost is at most eight times its number of bad labels. As $K+J\ge8$, over all failed stages the total cost in path labels is at most
\begin{equation}\label{eq:spider-batch-cost}
 (K+J)B\ll n(\log n)^4/\sqrt t.
\end{equation}
This bound applies also to any initial segment of the process. If a stage has a nonempty passing batch and no failed block, all the remaining legs have been assigned; that last stage uses at most $J+1$ extra path labels. If the list is empty, no testing or jump is needed.

\emph{The length budget.}
Choose $C$ in the theorem sufficiently large, after the preceding absolute constants, so that the right-hand side of~\eqref{eq:spider-batch-cost}, including its implied constant, is at most $t/4$. This follows from $t^{3/2}\ge C^{3/2}n(\log n)^4$. Also $J+1=o(t)$. There is no danger of running out of unused labels while testing or jumping: at the start of each stage the number of unused labels in $I_0$ equals the total order of the pending legs plus $t+1$ minus the current path order. Prior to the last stage, the latter order is at most $P_0+(K+J)B\le t/2$. Thus the entire nominal pending list would fit with more than $J+1$ labels to spare, so all expanded blocks and every proposed landing label are in $I_0$. This proves the length estimates inductively, rather than assuming the existence of a completed process. Each failed stage advances beyond its entire failed block, and costs at least one new path label, while every nonempty batch removes its legs from the pending list. There can therefore be only finitely many stages; the bound and the spare labels show that the only possible end is exhaustion of the pending list. Append all remaining labels consecutively to the path. Since every nondistinguished leg has received its exact number of distinct labels, the path has order exactly $t+1$. Assign it to the distinguished leg, with its initial vertex $x$ at the hub. All its edges are coprime, every other leg is attached by a coprime edge and internally labeled by a coprime path, and all $n$ labels are used exactly once. Undo any signed reflection. Since the starting interval was arbitrary, $T$ is uniformly prime.
\end{proof}

\begin{corollary}[Unrestricted spider diameter threshold]\label{thm:spider-diameter-sublinear}
For $n\ge17$, let $\delta_{\mathrm{sp}}(n)$ be the least integer $d$ such that all order-$n$ spiders of diameter at least $d$ are uniformly prime. Then this threshold exists, and
\[
 \boxed{\displaystyle
 \frac{\log n\,\log\log\log n}{\log\log n}
 \ll \delta_{\mathrm{sp}}(n)
 \ll n^{2/3}(\log n)^{8/3}=o(n)}
\]
as $n\to\infty$.
\end{corollary}
\begin{proof}
The path is uniformly prime and the star is not for $n\ge17$, giving existence. The brooms in Theorem~\ref{thm:diameter-growth} are spiders, providing the lower bound. The diameter of any spider is at most twice its longest leg, so the upper bound follows from Theorem~\ref{thm:spider-general-sublinear}.
\end{proof}

\begin{corollary}[Restricted diameter thresholds]\label{thm:broom-sublinear}
For fixed $s\ge1$, $q\ge0$, let $\delta_{s,q}^{\mathrm{sp}}(n)$ be the least sufficient diameter for order-$n$ spiders having at most $q+1$ legs longer than $s$. In particular $\delta_{1,0}^{\mathrm{sp}}(n)$ is the least sufficient diameter for brooms, with degenerate paths not affecting the threshold. For $n\ge17$ these thresholds exist, and uniformly in $s,q$,
\[
 \frac{\log n\,\log\log\log n}{\log\log n}
 \ll\delta_{s,q}^{\mathrm{sp}}(n)\ll n^{2/3}(\log n)^{8/3}=o(n)
\]
as $n\to\infty$.
\end{corollary}
\begin{proof}
The indicated family contains the brooms and is contained in the spider family, so the lower bound from Theorem~\ref{thm:diameter-growth} applies, and the upper bound follows from Corollary~\ref{thm:spider-diameter-sublinear}. The star and the path show existence for $n\ge17$.
\end{proof}

The gap between the logarithmic lower bound and the polynomial upper bound for $\delta_{\mathrm{sp}}(n)$ remains substantial. The batch construction uses the fact that after deleting one hub every component is a path, and does not give the required rooted labelings for general branching components.

\begin{corollary}[An unrestricted asymptotic upper improvement]\label{cor:diameter-deficit-diverges}
The least sufficient diameter for arbitrary trees of order $n$ satisfies
\[
 n-\delta(n)\longrightarrow\infty.
\]
More precisely, for every fixed integer $s\ge2$, all trees of sufficiently large order $n$ with diameter at least $n-s$ are uniformly prime.
\end{corollary}
\begin{proof}
A diametral path of such a tree contains at least $n-s+1$ vertices. Its internal vertices are not leaves, so the number of leaves is at most $(s-1)+2=s+1$. All trees satisfy the independence condition $\alpha(T)\ge\lceil n/2\rceil$. The bounded-leaf eventual classification (Theorem~\ref{thm:bounded-leaf-global}) therefore implies the result with the fixed leaf bound $s+1$. Thus $\delta(n)\le n-s$ for all sufficiently large $n$, for each fixed $s$.
\end{proof}

Combining Corollary~\ref{cor:diameter-deficit-diverges} and Theorem~\ref{thm:diameter-growth}, both $\delta(n)$ and $n-\delta(n)$ tend to infinity. The former is an arithmetic obstruction, while the latter is a consequence of the bounded-leaf classification; neither gives a sublinear upper bound for the general threshold.

\section{A common long-leg reservoir for two branching vertices}\label{nav:sec:two-hub-batch}
The batch argument in Theorem~\ref{thm:spider-general-sublinear} can be used for two hubs at once. The additional issue is to label their connecting path while keeping the two hub labels within the sparse-conflict sets. We call a path from a branching vertex to a leaf a pendant leg if its internal vertices have degree two; its length is its number of edges.

\begin{theorem}[Two branching vertices and a long pendant leg]\label{thm:two-hub-batch}
There exist absolute constants $C,\varepsilon,N_1>0$ with the following property. Let $T$ be a tree of order $n\ge N_1$ with exactly two vertices of degree at least three, at distance $D\ge1$. Choose a longest pendant leg of length $t$ and suppose that
\[
 t\ge C n^{2/3}(\log n)^{8/3}.
\]
Then $T$ is uniformly prime in either of the following cases:
\begin{enumerate}
\item $D$ is even, with no restrictions on any of the remaining pendant legs;
\item $D$ is odd, at least two of the other pendant legs have odd lengths, and either one of these odd lengths is at most $\varepsilon t/(\log n)^2$ or $D\ge t/(\log n)^2$.
\end{enumerate}
The pendant legs in (2) may be at either branching vertex; their multiplicities and all other lengths are unrestricted.
\end{theorem}
\begin{proof}
Write $A$ for the hub incident with the distinguished leg of length $t$, and $B$ for the other hub. The term ordinary leg will mean any pendant leg other than the distinguished one. The connector from $A$ to $B$ has $D$ vertices apart from $A$, including $B$. We shall label those vertices first, together with an initial segment of the distinguished leg, then use the rest of the distinguished leg as a common reservoir for the ordinary legs at both hubs.

Take an arbitrary interval of $n$ positive labels. As in Theorem~\ref{thm:spider-general-sublinear}, take even $k\ge12$ with $Q_k>n-1$ and $k=O(\log n)$, and call the unique multiple of $Q_k$ exceptional if it occurs. Set
\[
 L=\lfloor \eta t/(\log n)^2\rfloor,
\]
where $\eta$ is an absolute positive constant sufficiently small that $4k^2L+2k+1\le t/4$ for large $n$. Put $\varepsilon=\eta/32$; a length at most $\varepsilon t/(\log n)^2$ is at most $L/16$ for large $n$. Call an ordinary odd leg short in this proof if its length is at most $L/16$. We distinguish a small connector $D<L/4$ from a large connector $D\ge L/4$. In case (2) with a small connector there is at least one short odd ordinary leg, since $D\ge t/(\log n)^2$ would imply $D\ge L/4$.

\emph{Parity mode and the outer endpoint.}
If $D$ and all ordinary lengths are even, prescribe two even hub labels. Otherwise prescribe two odd hub labels. In the latter mode select one odd ordinary leg when $D$ is even, and two distinct odd ordinary legs when $D$ is odd. In the small odd-connector case choose at least one of the two selected legs short. The selected legs will be used only as needed for parity adjustment.

Use signed reflection to start the full interval at a nonexceptional odd endpoint if in the odd mode and such an endpoint exists; otherwise start at a nonexceptional endpoint. In the odd mode, if no nonexceptional odd endpoint exists and at least one selected leg has length $m>L/16$, allocate that leg an exterior block of $m$ labels at an even extreme, leaving an odd starting endpoint of the residual interval. We may reconsider the reflection to do this. The residual starting endpoint can be made nonexceptional, by the argument of Theorem~\ref{thm:spider-general-sublinear}: with just one even outer extreme the other, odd, extreme was exceptional; with two even extremes the two candidate new endpoints are distinct because $2m<n-1$ (here $m\le t$ and the connector has positive length). Use a long selected leg for this allocation if there is one; if the connector is small and odd, leave a selected short leg unallocated. No exterior leg is allocated otherwise. Denote the residual interval by $I_0=[a,a+n_0-1]$ in its chosen signed coordinates. Its first label is nonexceptional, and $n_0\ge t+D+1$. If the hubs are odd and $a$ is even, every selected leg is short and still pending; hence an odd short leg is available for the initial adjustment, as well as a second one if $D$ is odd. If $D$ is odd, at least one selected odd leg is always still pending, and in the small-connector case at least one of the pending selected legs is short.

\emph{Sparse-conflict hub choices.}
The averaging calculation of Theorem~\ref{thm:spider-general-sublinear} applies in any window of length comparable with $L$ inside the full interval, for either prescribed parity. More precisely there are $\gg L/(\log n)^2$ choices of a label $h$ whose neighbors, when in the interval, are nonexceptional and whose odd-prime conflict counts satisfy
\begin{equation}\label{eq:two-hub-conflict-bounds}
 \nu(h)\ll (n/t)(\log n)^3,\qquad
 \sigma(h)\ll (\log n)^2/\sqrt t.
\end{equation}
Here $h$ has no odd prime factor up to $c_0\sqrt L$ for a sufficiently small absolute $c_0>0$, and $\nu$ and $\sigma$ count and sum the reciprocals, respectively, of its odd prime divisors less than $n$. This follows from the same McNew rough-number lower bound and the prime-counting and reciprocal-square estimates used in \eqref{eq:spider-hub-bad-counts}: discard at most one quarter of the rough candidates for exceeding four times either average, and the at most two exceptional-neighbor exclusions. The constants may be chosen uniformly for the fixed window proportions used below. For the label of either hub, every subinterval of length $v$ contains at most $v\sigma(h)+\nu(h)$ other labels sharing an odd prime divisor with it. Two useful consequences are
\begin{equation}\label{eq:two-hub-local-small}
 L\sigma(h)+\nu(h)=o(L/(\log n)^2),\qquad
 n\sigma(h)+\nu(h)\ll n(\log n)^2/\sqrt t.
\end{equation}
Indeed $L\asymp t/(\log n)^2$, and the first ratio is bounded by a constant times $(\log n)^4/\sqrt t+n(\log n)^7/t^2=o(1)$ in the range of the theorem. The second bound is obtained as in \eqref{eq:spider-total-bad}.

Choose such a label $x$ for $A$ in $[a+\lceil L/4\rceil,a+\lfloor L/2\rfloor]$. The label of $B$, denoted by $y$, will be chosen in a second, disjoint window, with the same bounds. Call a label good for a hub if it shares no odd prime divisor with that hub label; as usual, for distinct labels in the interval a common prime is less than $n$. A good label of parity opposite to the hub is coprime to it, and for an odd hub every good distinct label is coprime to it. We postpone the labeling of any exterior allocated leg until both hubs are chosen; its length is $m>L/16$, so \eqref{eq:two-hub-local-small} ensures a good even label for its odd hub in its interior, at distance at least $2k$ from the extremes and not adjacent to the exceptional label. Orient that block to have nonexceptional far endpoint and apply Lemma~\ref{lem:directed-central-path}. This labels the exterior leg completely, regardless of which hub it meets.

\emph{Small connector.}
Suppose $D<L/4$. We allocate the connector on a consecutive block just beyond an adjustable cut $c\in[a+L,a+2L]$, with $c$ of the prescribed hub parity. If the connector length is odd, place one of the selected short odd legs, of length $p$, immediately before the connector; if it is even, put $p=0$ and do not place a leg before it. If the hubs are odd and $a$ is even, place another selected short odd leg, of length $q$, immediately after the connector (when $D$ is even this is the sole selected leg); otherwise put $q=0$. These choices are possible by the orientation and selection above. The block to be allocated now is $[c+1,c+R]$, where
\[
 R=p+D+q<3L/8+1,
\]
consisting of the optional ordinary leg before the connector, the connector, and the optional ordinary leg after it. Give the connector consecutively the $D$ labels $c+p+1,\ldots,c+p+D=y$, starting at the neighbor of $A$ and ending at $B$. Give the other allocated legs their own consecutive blocks, starting each at its lower endpoint adjacent to its respective hub. The prescribed parity of $y$ holds: $p=0$ for even $D$, and $p$ is odd for odd $D$, so $p+D$ is even. Also, in the even mode the first label of the connector is odd. The optional ordinary legs occur only in the odd mode.

Choose $y$ in the translated window determined by these values of $c$, using the sparse-conflict hub choices above. First exclude those $c$ for which $c$, or $b=c+R+1$, is exceptional. Require the first connector label and the first label of each optional leg at $A$ to be good for $x$. Each requirement excludes at most $O(L\sigma(x)+\nu(x))=o(L/(\log n)^2)$ choices of $y$, since the labels concerned are fixed translates of $y$ lying in windows of length $O(L)$. If the optional leg after the connector belongs to $B$, its first label is $y+1$, automatically coprime to $y$. If the optional leg before it belongs to $B$, its first label is $c+1=y-(p+D-1)$, requiring $\gcd(y,p+D-1)=1$. Since $1\le p+D-1<n$ in this case and $y$ is odd and rough up to $c_0\sqrt L$ in the odd primes, only $O(1)$ prime factors of this fixed difference can be forbidden (use $\log n/\log(c_0\sqrt L)=O(1)$). Each excludes at most $O(\sqrt L+1)$ labels in the candidate window. Thus all exclusions together are $o(L/(\log n)^2)$, and a choice of $y$ remains. The optional legs and all $D$ connector edges, including the edge from $x$, are now coprime.

Construct the path from $x$ to $a$ on $[a,c]$ using Lemma~\ref{lem:directed-central-path}; its parity condition holds because $x$ is even or $c$ odd. Choose by Lemma~\ref{lem:stem-power-jumps} an odd prime power $d\in[3L,3k^2L]$ coprime to $a$ such that $z=a+d$ has nonexceptional $z+1$. Set $w=a+4k^2L+2k$. The gaps $z-b$ and $w-z$ are at least $2k$ for sufficiently large $n$. If the hubs are even, $c$ and $R$ are even, so $b$ is odd. If the hubs are odd and $a$ even, the additional leg of length $q$ makes $R$ odd, and again $b$ is odd. If the hubs are odd and $a$ odd, $z$ is even. Thus the reflected Lemma~\ref{lem:directed-central-path} gives a path from $z$ to $w$ on $[b,w]$ in every case. The edge $az$ joins the two paths, so the resulting path starts at $x$, ends at $w$, and consumes the prefix of $I_0$ except for the connector and the optional legs. Its order is at most $t/4$ by the choice of $\eta$.

\emph{Large connector.}
Suppose $D\ge L/4$. If the hubs are even or $a$ odd, use the reflected Lemma~\ref{lem:directed-central-path} to construct an initial path from $x$ to $u=a+L$ on $[a,u]$. Otherwise put $u=a+4k^2L+2k$ and use one of the pending selected short odd legs of length $p$ for the initial modification. The desired initial path will be exactly the modified one of Theorem~\ref{thm:spider-general-sublinear}, with the reserved block $[c+1,c+p]$ for this leg. In both cases the terminal $u$ is fixed independently of the eventual choice of $y$. In the latter case we choose $y$ first as follows, so that the reserved leg may belong to either hub.

If $D$ is even put $m=0$; if $D$ is odd choose one of the still available selected odd legs, of length $m$, not the one reserved for the initial modification, if there is such a reservation. There is always such a leg by the preceding parity preparation (only one can have been allocated externally or to the initial modification, not both). Put $M=D+m$, which is even. We will skip a block of $M$ new labels, of which the first $D$ give the connector including $B$, and the optional last $m$ give that ordinary leg. Set $W=\lfloor L/100\rfloor$, $d_1=\lfloor D/2\rfloor$, $d_2=D-d_1$. Choose $y$ of the prescribed hub parity with the sparse-conflict bounds in the window
\[
 [u+d_1+\lfloor d_2/3\rfloor,\,u+d_1+\lfloor d_2/3\rfloor+W-1].
\]
For all $c\in[u,u+W]$ this window lies at distance at least $2k$ from both endpoints of $[c+d_1+1,c+D]$, since $d_2\ge L/8$ and $k=o(L)$. It is disjoint from the initial prefix. The entire proposed skipped block and the landing label $c+M+1$ fit in $I_0$: after the initial prefix the unused label count is the total size of the pending connector and ordinary legs plus the remaining budget of the distinguished path, at least $3t/4$ labels, which exceeds $W+1$. This count also verifies in advance that the above window lies in $I_0$.

If the initial modification is required, choose odd $c_0'\in[a+L,a+2L]$ such that $c_0'$ and $b_0=c_0'+p+1$ are nonexceptional, and $c_0'+1$ is good for the hub of the reserved leg (either $x$ or $y$). Such choices exist by \eqref{eq:two-hub-local-small}. Label this leg by $[c_0'+1,c_0'+p]$ consecutively. Exactly as in the small-connector construction, join the directed path from $x$ to $a$ on $[a,c_0']$ by an odd prime-power jump to a landing in $[a+3L,a+3k^2L]$ with nonexceptional successor, and then use the reflected directed path to $u$ on $[b_0,u]$. Here $b_0$ is odd. This consumes the prefix except the one assigned leg, and has order at most $t/4$. In the unmodified case the same order bound holds.

Choose $c\in[u,u+W]$ such that $c+D$ has the prescribed hub parity, $\gcd(c,M+1)=1$, and $c+1,c+D$ are nonexceptional. If $0<m\le L/16$, require also that $c+D+1$ is good for the hub of the leg of length $m$. There are $\gg W/\log n$ choices satisfying the parity and gcd conditions alone. Indeed $M+1$ is odd, so the required parity progression has the ordinary inclusion--exclusion density $\varphi(M+1)/(M+1)\gg1/\log n$ with counting error $O(2^{\omega(M+1)})=O(\sqrt n)$; the latter follows from the elementary divisor bound and $M+1\le n$. The main term dominates the error since $W\asymp t/\log^2 n$. The exceptional exclusions remove at most two choices, and the additional goodness exclusion, when needed, is $O(L\sigma(h)+\nu(h))=o(W/\log n)$ for its attaching hub label $h$. Thus a suitable $c$ exists.

Partition the connector block into $[c+1,c+d_1]$ and $[c+d_1+1,c+D]$. In the first choose a good label of parity opposite to $x$, at distance at least $2k$ from both extremes and with both neighboring labels nonexceptional. This is possible by \eqref{eq:two-hub-conflict-bounds} and \eqref{eq:two-hub-local-small}, since the block length is at least $L/8-1$ and at least $d_1/2-O(k)$ candidates are eligible before the goodness condition. Label a path from this chosen label to $c+d_1$ by the reflected directed-path lemma. Its far endpoint $c+1$ is nonexceptional; when $x$ is even, $D$ and $c$ are even, hence $c+1$ is odd as required for an odd starting label. When $x$ is odd the starting label is even. Use the directed-path lemma on the second half from $y$ to $c+d_1+1$: its far endpoint $c+D$ has the same parity as $y$ and is nonexceptional. The consecutive edge between the inner extremes joins these two paths, the second reversed. Adding the edge from $x$ to the chosen good first label creates exactly the $D$-edge connector from $A$ to $B$, with $B$ labeled $y$.

If $m>0$, allocate $[c+D+1,c+M]$ to the selected leg of length $m$. Its hub is odd. For $m\le L/16$ the consecutive labeling starts at a good label by the choice of $c$. For $m>L/16$ there is a good even label at distance at least $2k$ from both extremes and not adjacent to the exceptional label, by the same sparse-conflict bound used for the exterior leg. Orient the block to have nonexceptional far endpoint and use the directed-path lemma. This labels the optional leg. Finally extend the initial path from $u$ consecutively to $c$, and jump to $c+M+1$ using the coprimality condition on $c$. Thus its order is at most $t/4+W+1\le t/3$ for large $n$. All labels of the prefix ending at this landing have been assigned either to this path, the connector, or the ordinary legs already placed.

\emph{One reservoir for both hubs.}
The preceding constructions in either connector case yield a path starting at $x$, ending at the upper endpoint of a fully assigned prefix of $I_0$, of order at most $t/3$. The connector is assigned with exact length and prescribed endpoint labels $x,y$, as are any initial parity legs and the exterior leg if present. Every remaining ordinary leg must now be assigned to its respective hub. Declare a remaining label bad if it shares an odd prime divisor with either $x$ or $y$, and good otherwise. By~\eqref{eq:two-hub-local-small} the total number $B'$ of such bad labels is at most a constant times $n(\log n)^2/\sqrt t$. Since the two hubs have the same parity, the block tests and the accounting in the batch-shift construction of Theorem~\ref{thm:spider-general-sublinear} apply verbatim to this common bad set: short passing blocks start consecutively at a good label (the odd extreme for even hubs), and long passing blocks start at a good interior label of the parity opposite to their attaching hub. In the even mode all the ordinary lengths are even, so the at most two exceptional-boundary shift exclusions are exactly those in that proof. No exclusion is necessary for an odd hub. Every passing block is thus usable at either hub and is assigned to the one specified by the ordinary leg list. Failed expanded blocks are pairwise disjoint and cost at most $(K+J)B'\ll n(\log n)^4/\sqrt t$ path labels, with $J=O((\log n)^2)$ and $K=8(J+4k+4)$ as in that theorem. Choose $C$ sufficiently large that this cost is at most $t/4$. Before every stage the remaining labels equal the sizes of the pending ordinary legs plus the remaining distinguished-path budget, which is at least $t+1-t/3-t/4>J+1$. Therefore all tests and jumps fit, and the same termination and length argument applies. The final passing batch uses at most $J+1$ further path labels; after assigning every ordinary leg, append all remaining labels consecutively. The resulting path has exactly $t+1$ vertices with initial vertex $x$, completing the distinguished leg. The label assignment is bijective, contains the exact connector and all prescribed pendant lengths, and every edge is coprime. Undo signed reflection. As the initial interval was arbitrary, the theorem follows.
\end{proof}

\begin{corollary}[Even connector and a long exterior arm]\label{cor:two-hub-even-long-arm}
Theorem~\ref{thm:two-hub-batch}(1) applies, in particular, to all trees with two branching vertices at even distance whose longest pendant leg is at least $C n^{2/3}(\log n)^{8/3}$, even if the other hub has no long leg at all. Thus one long exterior arm, rather than two independently long arms, suffices. Moreover, if the connector length is at most $\gamma\operatorname{diam}(T)$ for a fixed $0\le\gamma<1$, then a sufficient diameter in case (1) is $2C(1-\gamma)^{-1}n^{2/3}(\log n)^{8/3}$.
\end{corollary}
\begin{proof}
Every path between leaves uses at most two pendant legs and at most the entire connector, so $\operatorname{diam}(T)\le 2t+D$. The imposed inequality on $D$ gives $t\ge(1-\gamma)\operatorname{diam}(T)/2$. Apply Theorem~\ref{thm:two-hub-batch}.
\end{proof}

The common reservoir removes the need for every high-degree vertex to have a long leg of its own. The remaining two-branch diameter problem includes the case of a long connector with all pendant legs short, as well as odd-connector parity cases outside Theorem~\ref{thm:two-hub-batch}. In particular the theorem does not establish a sublinear sufficient diameter for the unrestricted two-branch family.

\section{One long reservoir for bounded-order rooted components}\label{sec:rooted-module-reservoir}

The spider argument admits branching, and even cycles, in the components off the hub. Let $H$ be formed from a vertex $v$, a path of length $t$ attached at $v$, and pairwise disjoint nonempty connected rooted graphs $(H_i,w_i)$, each attached by the single edge $vw_i$. The roots need not be leaves. A component that is a path rooted at an endpoint will still be called an ordinary leg. The distinguished path is assumed to be at least as long as every ordinary leg. All other components will be called rooted pieces. A rooted piece of even order is odd-accessible if its root can receive an odd label in a coprime bijection on every consecutive interval of its order, of either starting parity, as in Definition~\ref{def:odd-accessibility}.

\begin{theorem}[Long-leg reservoir for rooted uniformly prime pieces]\label{thm:rooted-module-reservoir}
There are absolute constants $C,N_2>0$ with the following property. Let $H$ be as above, of total order $n\ge N_2$, and let $s\ge1$ be an upper bound on the orders of its rooted pieces. Assume that all rooted pieces are uniformly prime. If the orders of all nondistinguished components (ordinary legs and rooted pieces) are even, assume additionally that each rooted piece is odd-accessible. No odd-accessibility assumption is required if at least one nondistinguished component has odd order. Then
\[
 \boxed{\quad
 t^{3/2}\ge C n\bigl(s+(\log n)^2\bigr)(\log n)^2
 \quad\Longrightarrow\quad H\text{ is uniformly prime}.\quad}
\]
There is no restriction on the number of pieces, their internal degrees or numbers of branches or cycles, or the lengths and multiplicities of the ordinary legs.
\end{theorem}
\begin{proof}
We use the notation, estimates and directed path lemmas of Theorem~\ref{thm:spider-general-sublinear}. If there are no nondistinguished components, or just one ordinary leg and no rooted pieces, the resulting graph is a path. Otherwise put
\[
 L=\lfloor\eta t/(\log n)^2\rfloor,qquad
 H_0=\lceil A(n/t)(\log n)^3\rceil.
\]
Here $\eta>0$ is chosen small enough for the initial path length estimate of that theorem, and $A$ is chosen sufficiently large as there. Choose an even $k=O(\log n)$, $k\ge12$, with $Q_k>n-1$. A label divisible by $Q_k$ is exceptional; at most one occurs in the full interval. Our assumed inequality implies the spider lower bound (on changing the constant), and also
\[
 s=o(L),\qquad
 s\frac{(\log n)^2}{\sqrt t}\le\frac{t}{Cn}\le\frac1C,
 \qquad
 \frac{sn(\log n)^5}{t^2}
 \le \frac{(\log n)^3}{C\sqrt t}=o(1).
 \tag{\ref{thm:rooted-module-reservoir}a}\label{eq:module-budget}
\]
For the first assertion use $s/L\ll\sqrt t/(Cn)\le1/(C\sqrt n)$ with the fixed $\eta$. The little-oh estimates are uniform in the indicated parameter range.

Prescribe an even hub when all nondistinguished components have even order, and an odd hub otherwise. In the odd mode select a component of odd order $m$. Prefer a rooted piece of odd order if one exists; otherwise select an odd ordinary leg. Orient the interval by signed reflection as in the spider theorem, starting at a nonexceptional endpoint in the even mode and, if possible, at a nonexceptional odd endpoint in the odd mode. The only special case is when the hub is to be odd but no nonexceptional odd extreme is available. There is then a nonexceptional even extreme. If the selected component is an ordinary leg with $m\ge H_0$, use the exterior allocation of Theorem~\ref{thm:spider-general-sublinear}: remove $m$ labels from an even extreme so that the residual interval begins at a nonexceptional odd label in its chosen orientation. The proof of that allocation applies because $m\le t$ and, in the case of two even extremes, $2m<n-1$ unless the graph is a path, already treated. If the selected component is a rooted piece, or is an ordinary leg with $m<H_0$, instead reserve it for the initial path modification below and orient to start at a nonexceptional even extreme. In all cases the resulting central interval $[a,a+n_0-1]$ includes the entire distinguished leg and hub.

Select a hub label $x$ of the prescribed parity in $[a+\lceil L/4\rceil,a+\lfloor L/2\rfloor]$ by the rough-number and averaging argument of Theorem~\ref{thm:spider-general-sublinear}. In particular its immediate neighbors are nonexceptional and, writing $\nu(x)$ for the number of its odd prime divisors less than $n$ and $\sigma(x)$ for their reciprocal sum, we have
\[
 \nu(x)\ll (n/t)(\log n)^3,\qquad
 \sigma(x)\ll (\log n)^2/\sqrt t.
\]
A label distinct from $x$ is bad when it shares an odd prime divisor with $x$ and good otherwise. Every subinterval of length $v'$ contains at most $v'\sigma(x)+\nu(x)$ bad labels, and the total number $B$ of bad labels satisfies $B\ll n(\log n)^2/\sqrt t$. All these implied constants are absolute. In the odd mode any good label distinct from $x$ is coprime to $x$, and in the even mode a good odd label is coprime to $x$.

If an exterior ordinary leg was allocated, label it by the directed central path construction of the spider proof, from a good even interior label, starting that leg at its neighbor of $v$. This is possible because $m\ge H_0$ gives $m\sigma(x)+\nu(x)\le m/8$ on choosing $A$ large enough and $n$ sufficiently large; the available interior has length $m-O(k)$.

We next construct an initial path from $x$ to the upper endpoint of a fully assigned prefix of the central interval, of order at most $t/4$. Except in the reserved-component case, we use the reflected directed central path lemma on $[a,a+L]$, just as in the spider proof. Suppose now that a component of odd order $m$ was reserved, so that $a$ is even and $x$ odd. If it is an ordinary leg, the initial modification in the spider proof applies without change. If it is a rooted piece, choose an odd $c\in[a+L,a+2L]$ such that neither $c$ nor $b=c+m+1$ is exceptional, and every label of
\[
 [c+1,c+m]
\]
is good. For each of the $m$ translated positions the number of bad choices of $c$ is at most $(L+1)\sigma(x)+\nu(x)$. Thus the total excluded for goodness is bounded by
\[
 s\bigl((L+1)\sigma(x)+\nu(x)\bigr).
\]
After division by $L$, this is at most an absolute constant times
$s(\log n)^2/\sqrt t+sn(\log n)^5/t^2$, which by~\eqref{eq:module-budget} is smaller than $1/8$ when $C$ is sufficiently large and then $n$ sufficiently large. The at most two exceptional exclusions do not exhaust the remaining odd choices. Label the reserved rooted piece on this entire block using its uniform primality. Every possible root label is coprime to the odd $x$, so attach it at $v$.

For either reserved component we now have $c$ and $b$ nonexceptional, with $c$ odd and $b$ odd, and $m=o(L)$ (for the ordinary leg this follows from $m<H_0=o(L)$). Use Lemma~\ref{lem:directed-central-path} on $[a,c]$ from $x$ to $a$. By Lemma~\ref{lem:stem-power-jumps} take a coprime odd prime-power jump from $a$ to $z=a+d$, with $3L\le d\le3k^2L$ and $z+1$ nonexceptional. Put $w=a+4k^2L+2k$. The two margins of $z$ in $[b,w]$ exceed or equal $2k$, and $b$ is odd. The reflected directed lemma yields a path from $z$ to $w$. Join by the edge $az$. This consumes the prefix $[a,w]$ except for the reserved component, and the order bound follows from the choice of $\eta$. Thus in every case the distinguished path starts at $x$, has order at most $t/4$, and its last label is the upper endpoint of the fully assigned prefix.

Finally extend this path by the common-shift batching procedure in Theorem~\ref{thm:spider-general-sublinear}, now testing a list of all pending components in any fixed order. Retain its $J=O((\log n)^2)$, $K=8(J+4k+4)$ and the tests for ordinary legs. For a rooted piece of order $v'\le s$, with nominal consecutive block $[u',u'+v'-1]$, test that every label of $[u',u'+v'-1+J]$ is good. If this test passes, every shifted block of order $v'$ with shift between zero and $J$ has a coprime labeling of that rooted piece. In the odd-hub mode any such labeling works at the attachment. In the even-hub mode every piece has even order and is odd-accessible on both starting parities; take its root odd. Reflection of negative intervals is allowed because absolute values reverse their order and preserve coprimality and label parity.

The batch jump over a passing list of total order $M$ still requires only $\gcd(u+j,M+1)=1$ at the current path endpoint $u$, using the same three Jacobsthal shift choices. The at most two exceptional-boundary exclusions for long ordinary legs in the even mode are unchanged; the rooted-piece test has no exceptional-boundary exclusion. If the first failed component is a rooted piece, absorb its entire expanded block into the distinguished path exactly as for a short failed leg, spending $v'+J\le s+J$ new path labels and retaining that component in the pending list. Its expanded block contains at least one bad label. As in the spider proof, expanded failed blocks from different stages are disjoint and all newly consumed path labels of a failed stage lie outside the assigned component blocks. For failed ordinary legs the original accounting applies. Hence the total cost of failed stages is now at most
\[
 (K+J+s)B\ll
 \frac{n\bigl(s+(\log n)^2\bigr)(\log n)^2}{\sqrt t}
 \le t/4
\]
on increasing $C$. A final nonempty passing batch costs at most $J+1=o(t)$. Before every stage, the number of unused labels is the total order of the pending components plus the remaining distinguished-path budget, which is at least $t+1-t/4-t/4>J+1$. This validates the nominal tests and jumps inductively, including their expanded blocks. The same termination argument as before exhausts the pending list, and appending the unused final labels consecutively gives exactly $t+1$ vertices on the distinguished path. Each piece is assigned its exact order, its internal labeling is coprime, and its attaching edge is coprime by construction. This proves uniform primality.
\end{proof}

\begin{corollary}[A sublinear diameter regime with unbounded branching]\label{cor:rooted-module-diameter}
Consider the class of trees which at some vertex decompose into ordinary legs and rooted pieces satisfying the hypotheses of Theorem~\ref{thm:rooted-module-reservoir}, each piece of order at most $s=s(n)$. There is an absolute $C_1$ such that for all sufficiently large $n$ a sufficient diameter for this class is
\[
 C_1\bigl[n\bigl(s+(\log n)^2\bigr)(\log n)^2\bigr]^{2/3}.
\]
In particular the bound is $O(n^{2/3}(\log n)^{8/3})$ for bounded piece orders, and is $o(n)$ whenever $s=o(\sqrt n/(\log n)^2)$. The number of branching vertices of these trees is unrestricted.
\end{corollary}
\begin{proof}
Let $t$ be the length of the longest ordinary leg if there is one, and put $t=0$ otherwise. Each vertex lies at distance at most $\max(t,s)$ from the specified hub, so the diameter is at most $2\max(t,s)$. For $s\le n$ and large $n$, the stated threshold with $C_1$ sufficiently large exceeds $2s$ (one can replace $s$ by $\min(s,n)$). Hence a tree satisfying it has an ordinary leg with length large enough for Theorem~\ref{thm:rooted-module-reservoir}. Use this leg as the distinguished one. The asymptotic statements follow by evaluating the bound.
\end{proof}

The even-order root condition includes, for instance, a path rooted at any vertex: if the root is internal use Lemma~\ref{lem:odd-branch-interface}, and for a leaf use the consecutive labeling beginning at the odd extreme. It also includes a broad class of genuinely branching pieces.

\begin{corollary}[Arbitrary uniformly prime corona cores in the pieces]\label{cor:rooted-module-coronas}
In Theorem~\ref{thm:rooted-module-reservoir} one may use arbitrary rooted pieces of the form $F\circ K_1$, with $F$ a connected uniformly prime graph and the attachment root any original vertex of $F$. Such a piece of order $2|V(F)|$ is odd-accessible on both starting parities. Consequently an arbitrary collection of these pieces, ordinary legs, and odd-order uniformly prime rooted pieces satisfies the theorem whenever the displayed length condition holds.
\end{corollary}
\begin{proof}
On a consecutive interval of even order, partition the labels into consecutive pairs. Apply Lemma~\ref{lem:affine-rooted-transfer} with $q=2$ to label $F$ on the progression of odd members of the pairs coprimely; this is possible since $\tau^{(2)}(F)\le\tau(F)<\infty$. Give each new leaf the even partner of its original vertex. All original vertices, and in particular any prescribed root among them, receive odd labels. This works on every even interval regardless of starting parity. The general theorem applies, with its odd mode whenever an odd nondistinguished component occurs and its even mode otherwise.
\end{proof}

For general connected graphs the extra parity hypothesis cannot simply be discarded. Let $P$ be the triangle with one pendant leaf, rooted at that leaf. The graph $P$ is uniformly prime: on any interval of four consecutive labels assign the triangle the two odds and the even integer between them; the remaining even integer is coprime to the adjacent extreme odd integer, which can be placed at the triangle attachment. The root is necessarily even in every such labeling since a triangle contains at most one even-labeled vertex. Take any $r\ge1$ copies of $P$ as rooted pieces at a common hub, and a distinguished path of any positive even length $t=2h$. The resulting graph has order $1+2h+4r$. An independent set excluding the hub has size at most $h+2r$; one including the hub has size at most $1+h+r$, since the attachment leaves of the copies are forbidden and the remaining triangles have independence number one. Both bounds are at most $h+2r$, attained by the first choice. Thus $\alpha(H)=(|V(H)|-1)/2$, and the graph is not uniformly prime for any such $t$. This obstruction lies outside the tree class and does not settle whether all uniformly prime even-order rooted trees are odd-accessible.

The diameter result is a partial extension beyond spiders, not an upper bound for the threshold on arbitrary trees. It requires a vertex separating all non-leg components into suitably labelable pieces of controlled size. It does not handle an arbitrary long connector joining large branching cores.

\chapter{Basic unicyclic families}\label{nav:chap:unicyclic}

\section{Unicyclic graphs with one or two attached paths}\label{nav:sec:triangles}
\begin{definition}[Tadpoles and two-arm triangles]\label{def:tadpole-triangle}
Write $U_{r,t}$ for a cycle of length $r$ with a path of length $t$ attached to one cycle vertex. Write $T_{r,s}$ for a triangle with paths of lengths $r,s$ attached at distinct triangle vertices.
\end{definition}

\subsection{Complete classification for a single attached path}
The graphs $U_{m,t}$ are also called tadpole graphs. Their ordinary prime labelings are classical; see, for example, the work on unions of tadpoles in~\cite{PatelVasava2022}. Arockiamary and Vijayalakshmi~\cite[Theorems 3.3 and 3.4]{ArockiamaryVijayalakshmi2019} stated $k$-prime results for tadpoles, including even cycle lengths, but their consecutive-cycle construction for even lengths only verifies the starts for which $\gcd(k,m-1)=1$. The missing cases cannot be discarded under uniform primality. We give a complete proof, using the Hamiltonicity theorem of Bani Mostafa and Ghorbani~\cite{BaniMostafaGhorbani2021}, together with a construction that also controls the position of the cycle labels and the pendant path.

For every integer $j\ge3$ put
\[
 Q_j=\prod_{\substack{p<j\\p\text{ odd prime}}}p.
\]
The odd-cycle assertion of~\cite[Theorem 2.33]{cat:AbughneimAbughazaleh2024} is correct, but the inference in its consecutive-label proof that $k$ odd implies $\gcd(k,k+2m)=1$ fails, for example at $k=m=3$. The complete criterion we use is the earlier Hamiltonicity result of Bani Mostafa and Ghorbani.

\begin{theorem}[Bani Mostafa--Ghorbani~\cite{BaniMostafaGhorbani2021}]\label{thm:interval-hamiltonicity}
The coprimality graph of an integer interval $[b,b+m-1]$, $m\ge3$, is Hamiltonian if and only if one of the following holds:
\begin{enumerate}
\item $m$ and $b$ are both odd;
\item $m$ is even and neither $b$ nor $b+m-1$ is divisible by $Q_m$.
\end{enumerate}
\end{theorem}

\begin{theorem}[Special even-interval cycle; proof of Bani Mostafa--Ghorbani Theorem~12]\label{thm:special-even-cycle}
For an even interval $[b,c]$ of order $n\ge4$, if $Q_n\nmid b$ and $Q_n\nmid c$, there is a coprime Hamiltonian cycle containing both boundary edges $\{b,b+1\}$ and $\{c-1,c\}$.
\end{theorem}
This is the stronger induction statement explicitly established in the proof of Theorem~12 of arXiv:2005.06308v2 by Bani Mostafa and Ghorbani~\cite[pp.~7--9, proof of Theorem~12 in the preprint]{BaniMostafaGhorbani2021}. Their induction starts with the boundary-edge property for orders $4,6,8,10$ and proves it at larger even orders. The statement extends to signed intervals by negating and reversing if necessary. Deleting either boundary edge gives the corresponding prescribed-ended Hamiltonian path.

For our constructions the intervals consist entirely of positive or entirely of negative integers; negating all signs preserves coprimality. The even-cycle condition has a particularly simple interpretation: a contiguous block of even length is unusable as cycle labels precisely when one of its endpoints is divisible by every odd prime less than its length.

\begin{lemma}[A single jump in the pendant path]\label{lem:tadpole-jump}
Let $m$ be even and $t\ge2$. Write $C=a+m+t-1$ and $D=C-a$. Suppose there is an integer $d$ with
\[
 m+1\le d\le D,\qquad \gcd(C,d)=1,
 \qquad d\not\equiv C+1,C+m\pmod{Q_m}.
\]
Then $U_{m,t}$ has an $a$-prime labeling in which the cycle labels form a contiguous interval, the leaf receives $a$, and all edges of the attached path, including its first edge at the root, are consecutive-label edges except one. The analogous statement holds in the reflected interval $[-C,-a]$, giving a labeling with the leaf at $C$ after taking negatives.
\end{lemma}
\begin{proof}
Set $j=d-m$, so $1\le j\le t-1$. Use the interval
\[
 [C-d+1,C-j]=[C-d+1,C-d+m]
\]
for the $m$ cycle labels. Its endpoints are not divisible by $Q_m$ by hypothesis, so Theorem~\ref{thm:interval-hamiltonicity} supplies a Hamiltonian cycle on them. Rotate it so that $C-j$ is at the attachment vertex. The remaining $t$ labels, from the leaf towards the cycle root, are ordered as
\[
 a,a+1,\ldots,C-d,\quad C,C-1,\ldots,C-j+1.
\]
All labels are used exactly once. The only nonconsecutive edge of this path is from $C-d$ to $C$, which is coprime by the gcd hypothesis; the final edge to $C-j$ is consecutive. Reflection preserves the conditions on the coprimality graph and the resulting labeling.
\end{proof}

\begin{figure}[htbp]
\centering
\begin{tikzpicture}[font=\small, v/.style={circle,draw,fill=white,inner sep=2pt,minimum size=6mm}]
\node[v] (a) at (-3.8,0) {$3$};
\node[v] (b) at (-2.7,0) {$4$};
\node[v] (c) at (-1.6,0) {$9$};
\node[v] (d) at (-.5,0) {$8$};
\node[v] (e) at (1,0) {$7$};
\node[v] (f) at (1,1.25) {$6$};
\node[v] (g) at (-.5,1.25) {$5$};
\draw (a)--(b) (c)--(d)--(e)--(f)--(g)--(d);
\draw[blue!75!black,very thick] (b)--node[above=6pt] {$d=5$} (c);
\node[below=5pt] at (a) {leaf};
\node[below=5pt] at (d) {root};
\node at (.25,.65) {$C_4$};
\end{tikzpicture}
\caption[A single-jump labeling of $U_{4,3}$]{A labeling of $U_{4,3}$ on $[3,9]$. Neither end block $[3,6]$ nor $[6,9]$ is Hamiltonian; the internal cycle block $[5,8]$ succeeds after the single coprime jump $4$ to $9$.}
\label{fig:tadpole-jump}
\end{figure}
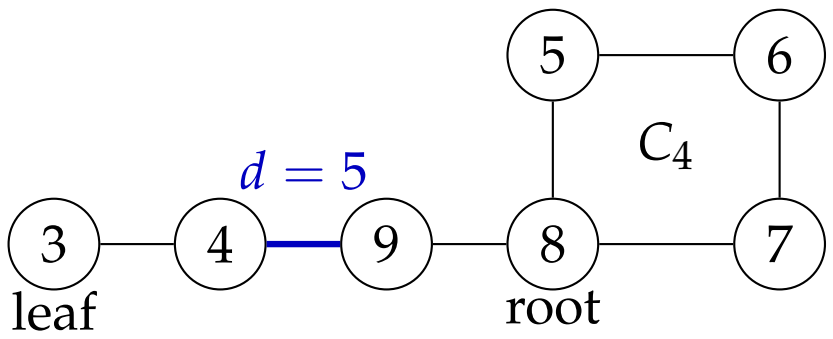

\begin{theorem}[Exact tadpole classification]\label{thm:tadpole-classification}
Let $m\ge3$ and $t\ge1$. Then $U_{m,t}$ is uniformly prime if and only if
\[
 \boxed{\ m\text{ is even, or }t\text{ is odd}.\ }
\]
When $m$ is odd and $t$ is even, it has an $a$-prime labeling exactly for odd $a$. Moreover, in every admissible interval there exists a labeling in which the cycle labels are consecutive, the leaf receives an extreme label of the interval, and at most one edge of the attached path has nonconsecutive labels.
\end{theorem}
\begin{proof}
For odd $m$, if $t$ is even and $a$ is even, the order $N=m+t$ is odd and there are $(N+1)/2$ even labels, whereas the independence number is at most $(m-1)/2+t/2=(N-1)/2$. This is impossible. For odd $a$ put the cycle at the beginning of the interval and label the attached path consecutively afterwards. If $a$ is even and $t$ odd, put the cycle at the end of the interval starting at $a+t$, which is odd, and label the path consecutively backwards from its beginning. The cycle exists by part 1 of Theorem~\ref{thm:interval-hamiltonicity}; the attachment vertex is chosen to have the nearest cycle endpoint label. This proves all the odd-cycle assertions.

Now let $m$ be even. Use the notation $n=m-1$, $Q=Q_m$, $C=a+m+t-1$ and $D=C-a=n+t$. If either of the two end blocks $[a,a+n]$ or $[a+t,C]$ is Hamiltonian, put the cycle there and label the remaining tail by consecutive integers, starting from the nearer endpoint of the cycle block. We may therefore assume that both end blocks fail, that is,
\begin{equation}\label{eq:tadpole-bad-ends}
 Q\mid a\text{ or }Q\mid a+n,
 \qquad
 Q\mid a+t\text{ or }Q\mid C.
\end{equation}
A reflection means replacing the interval by $[-C,-a]$, using the construction there, and restoring positive labels by negation. This is permitted because the Hamiltonicity theorem holds for arbitrary integer starts.

\emph{Case 1: $m=4$.} Here $Q=3$, and~\eqref{eq:tadpole-bad-ends} implies $3\mid a$ and $3\mid t$, so $3\mid C$ and $3\mid D$, with $D\ge6$. We require a jump $d\equiv2\pmod3$ of size between $5$ and $D$. If $D$ is even, $D-1$ is odd and congruent to two modulo three. It has an odd prime factor $p\equiv2\pmod3$, necessarily $5\le p\le D-1$. Since $p\nmid D$, it cannot divide both extreme labels, so orient the interval to have $p\nmid C$ and use $d=p$. If $D$ is odd, then $D\ge9$ and the extreme labels have opposite parity. Orient so $C$ is odd and take $d=8$. In either case $d$ is coprime to $C$, and the forbidden residues $C+1,C+m$ both equal one modulo three. Lemma~\ref{lem:tadpole-jump} applies.

For the rest of the proof $m\ge6$. We record the estimates
\begin{equation}\label{eq:tadpole-primorial}
 Q>2m-1,\qquad Q>2m^2\quad(m\ge12).
\end{equation}
For $m=6,8,10$ the first estimate is immediate from $Q=15,105,105$. For $m\ge12$, at $M=12$ the product is $1155>8M^2$. By Bertrand's postulate, $Q_{2M}$ includes an additional prime strictly between $M$ and $2M$, so $Q_{2M}>4Q_M$. Inductively $Q_M>8M^2$ for $M=12\cdot2^k$. For $M\le m<2M$ we have $Q_m\ge Q_M>2m^2$, proving~\eqref{eq:tadpole-primorial}.

\emph{Case 2: both outer endpoints are divisible by $Q$.} In this case $Q\mid D$, so $D\ge Q$. The integer $D-2$ is coprime to $Q$ and is congruent to $-2$ modulo $Q$. We claim it has an odd prime factor $p$ with
\[
 p\not\equiv1,m\pmod Q.
\]
Every odd prime factor exceeds $m$ since $D-2$ is coprime to $Q$. If all such factors were $1$ or $m$ modulo $Q$, each would be a power of two modulo $15$. Indeed, $15\mid Q$, and the residue $m$ can occur only if $\gcd(m,Q)=1$, forcing $m$ to be a power of two. This would make $D-2$ a power of two modulo $15$, whereas $-2\equiv13\pmod{15}$ lies outside $\{1,2,4,8\}$.

As $p\mid D-2$ and $p$ is odd, $p\nmid D$. Thus after reflection if necessary one has $p\nmid C$, with $Q\mid C$ still holding. The choice $d=p\in[m+1,D-2]$ satisfies all three conditions of Lemma~\ref{lem:tadpole-jump}.

\emph{Case 3: at least one inner endpoint is divisible by $Q$.} We may assume this after excluding Case 2. Reflect if needed to ensure $Q\mid a+t$. Then $C\equiv n\pmod Q$. By~\eqref{eq:tadpole-bad-ends}, either $t\equiv0\pmod Q$ (if $Q\mid a$) or $t\equiv n\pmod Q$ (if $Q\mid a+n$). Thus the forbidden jump residues are $m$ and $2m-1$ modulo $Q$.

First suppose $t=n$. Since $0<n<Q$, the left bad endpoint must be $a+n$, and hence $a\equiv-n$ and $C\equiv n\pmod Q$. By Bertrand's postulate choose a prime $p$ strictly between $n$ and $2n=D$. It is odd, so $p\ge m+1$, and $p\nmid D$. Since the inner endpoints in this subcase are both divisible by $Q$, reflection preserves the end residue $C\equiv n\pmod Q$. Orient so $p\nmid C$. By~\eqref{eq:tadpole-primorial}, $m<p<2m-1<Q$, so neither forbidden residue occurs. Use $d=p$ in Lemma~\ref{lem:tadpole-jump}.

Otherwise $t\ge Q$. We seek an integer $m<d<Q$ coprime to $C$ and different from $2m-1$. For $m=6,8,10$, take respectively $d=9,9,25$: their prime factors divide $Q$ but not $n$, so they are coprime to $C\equiv n\pmod Q$. For $m\ge12$, since $Q>n$, some odd prime $q<m$ does not divide $n$. Let $d$ be the least power of $q$ strictly greater than $m$. It is at most $qm<m^2<Q$. If $d=2m-1$, instead use the next power of $q$, of size less than $2m^2<Q$. In either case $d$ is coprime to $C$, is different from the two excluded residues $m,2m-1$, and satisfies $d<D=n+t$. The jump lemma applies.

These cases exhaust~\eqref{eq:tadpole-bad-ends}. Each of the constructions uses a contiguous cycle block and a leaf at an extreme label, with at most one nonconsecutive tail edge. This proves the theorem.
\end{proof}

\begin{corollary}[Unicyclic graphs with one leaf]\label{cor:unicyclic-one-leaf}
Every connected unicyclic graph with exactly one pendant vertex is a tadpole. It is uniformly prime if and only if its cycle is even or its unique pendant path has odd length. Equivalently, in this class uniform primality is characterized exactly by
\[
 \alpha(G)\ge \left\lceil |V(G)|/2\right\rceil .
\]
\end{corollary}
\begin{proof}
In a connected unicyclic graph the sum of the degrees is twice its order. Consequently the number of vertices of degree one equals $\sum_{d(v)\ge3}(d(v)-2)$. With one leaf there is exactly one vertex of degree three and all other vertices have degree two, except the leaf. This is precisely $U_{m,t}$. Its independence number is $\lfloor m/2\rfloor+\lceil t/2\rceil$: the upper bound follows by splitting cycle and external path, and the lower bound follows by choosing a maximum independent set in the cycle that excludes the root and a maximum independent set among the external path vertices. Comparing this number with $\lceil(m+t)/2\rceil$ gives exactly the condition of Theorem~\ref{thm:tadpole-classification}.
\end{proof}

\begin{corollary}[When a jump is necessary]\label{cor:tadpole-exception-density}
Let $m\ge6$ be even and $t\ge1$, with $Q=Q_m$ and $n=m-1$. Among the starts modulo $Q$, the number for which no labeling with contiguous cycle labels and entirely consecutive tail edges exists is
\[
 \begin{cases}
 2,&t\equiv0\pmod Q,\\
 1,&t\equiv n\text{ or }-n\pmod Q,\\
 0,&\text{otherwise}.
 \end{cases}
\]
For $m=4$, this number is one when $3\mid t$ and zero otherwise. In all the exceptional cases a single nonconsecutive tail edge suffices.
\end{corollary}
\begin{proof}
If the cycle labels form an interval and all tail edges are consecutive, the $t$ external vertices of the path must have successive distinct labels differing by one; they therefore form a consecutive interval, and together with the cycle labels partition the full interval into two blocks. Hence the cycle must lie at one end. Conversely a Hamiltonian cycle at either end can be joined to a consecutive path. The bad residues are exactly the intersection of $\{0,-n\}$ and $\{-t,-t-n\}$ modulo $Q$ by Theorem~\ref{thm:interval-hamiltonicity}. For $m\ge6$, $Q>2n$ by~\eqref{eq:tadpole-primorial}, so the displayed counts follow. For $m=4$ both sets are singletons modulo three. Theorem~\ref{thm:tadpole-classification} supplies the single-jump labeling in each bad residue.
\end{proof}

\begin{corollary}[Parity-template classification for tadpoles]\label{cor:tadpole-two-templates}
A uniformly prime tadpole with odd cycle length $m$ admits a fixed offset template for each starting parity if and only if $m-1$ is a power of two. Its template complexity is exactly two in that case and is greater than two otherwise. An even-cycle tadpole cannot admit such a pair of parity templates, although if $m-1$ is an odd prime power $p^e$ and $p\nmid t$, its unrestricted template complexity is exactly two.
\end{corollary}
\begin{proof}
In a fixed template valid for every start of one parity, every edge difference is a power of two: an odd prime factor of a difference permits a simultaneous choice of the start parity and a residue making both labels divisible by that prime. A nonunit power-of-two difference must join odd labels. For an odd-cycle uniformly prime tadpole, $t$ is odd by Theorem~\ref{thm:tadpole-classification}. The order is even and the independent even labels must saturate both the cycle bound $(m-1)/2$ and the tail bound $(t+1)/2$. Precisely one cycle edge joins two odd labels, while all remaining cycle edges join opposite parities and must have difference one. Removing the odd--odd edge thus gives a path whose $m$ labels form a consecutive monotone run. Its closing edge has difference $m-1$, which must be a power of two. Conversely if this arithmetic condition holds, put the cycle on an odd-start end block as in the theorem, in increasing or decreasing order, and use consecutive tail labels. These two parity-dependent templates suffice.

To see that two arbitrary offset templates for a nonbipartite tadpole must be parity templates, each has a nonunit edge difference (otherwise the graph would be a subgraph of a path). If distinct primes divided differences in the two respective templates, the Chinese remainder theorem would give a start at which both templates fail. Thus all nonunit differences of both templates are powers of one common prime $p$. If $p$ is odd, all edges have odd offset differences, making the graph bipartite, a contradiction. Therefore $p=2$ and each template works on one starting parity. This proves the claimed exact complexity, since no graph containing a cycle admits a single universal template.

For even $m$, choose the starting parity with $\lceil(m+t)/2\rceil$ even labels. The tail can contain at most $\lceil t/2\rceil$ of them, hence the cycle contains exactly $m/2$ even labels. The cycle must alternate numerical parity and every edge in a parity template would have difference one, which cannot form a cycle. On the other hand, if $m-1=p^e$ and $p\nmid t$, the consecutive ordering with the cycle at the left end has only the closing-edge obstruction $p\mid a$; with the cycle at the right end the only obstruction is $p\mid a+t$. These are disjoint, giving two covering templates.
\end{proof}

\begin{theorem}[Template bounds independent of tail length]\label{cor:tadpole-template-bound}
Let $Q=Q_m$ and suppose that $U_{m,t}$ is uniformly prime. Then
\[
 \tau(U_{m,t})\le
 \begin{cases}
 2(1+Q-\varphi(Q)),&m\text{ odd},\\
 Q+1,&m\text{ even}.
 \end{cases}
\]
For even $m$, let $R$ count residues $a\bmod Q$ for which both
$\gcd(a,m-1)$ and $\gcd(a+t,m-1)$ exceed one. Then
$\tau(U_{m,t})\le 2+R+\mathbf1_{\{R>0\}}$.
Each bound uses only prime divisors below $m$ in the edge differences, with at most one additional prime.
\end{theorem}
\begin{proof}
For odd $m$ fix the starting parity and place the cycle at the end that gives it an odd first label $b$. The natural cyclic order works whenever $b$ is a unit modulo $Q$, since its only nonunit difference is $m-1$. For each of the other $Q-\varphi(Q)$ residues, one cycle suffices since parity and $b\bmod Q$ determine all edge tests. The tail is consecutive.

For even $m$ every coprime cycle on a consecutive block alternates parity. Hence all its edge differences are odd and smaller than $m$. The same offset cycle works for every translation of its block by a multiple of $Q$, even when the starting parity changes. Each good residue in Corollary~\ref{cor:tadpole-exception-density} therefore costs at most one template.

For $m\ge6$ and $t\equiv0\pmod Q$, each of the two bad residues has just one inner endpoint divisible by $Q$. Orient it as in Case 3 of Theorem~\ref{thm:tadpole-classification}. Since $t\ge Q$, the jump is a fixed odd prime power with base dividing $Q$ and the orientation is fixed by the residue. Thus each costs one template. In every other exceptional case, including $m=4$, there is only one bad residue. Fix the jump chosen in the proof, allowing either orientation. In each orientation the cycle start is fixed modulo $Q$ and a single offset cycle suffices. The choice of orientation handles the jump condition, including the jump of eight for $m=4$. Thus at most one extra template is needed over the $Q$ residues.

Finally, two natural cyclic orders, one at each end with a consecutive tail, cover all but the $R$ stated residues. Every prime dividing $m-1$ divides $Q$, so these tests are well defined. Cover the remaining residues as above. The cycle differences are below $m$ and the only possible extra prime comes from the fixed jump.
\end{proof}

\subsection{Two paths attached at distinct vertices of a triangle}

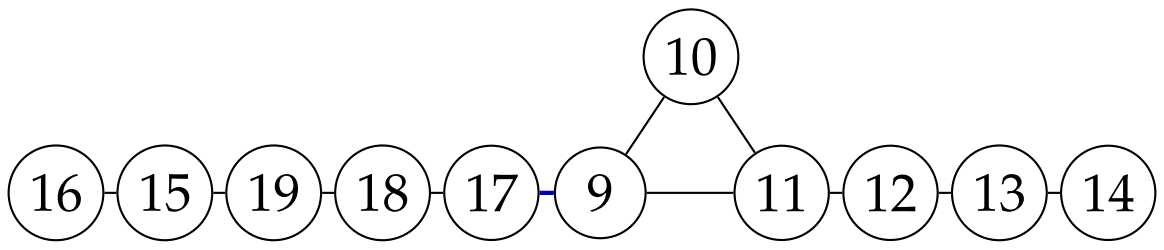
\begin{figure}[htbp]
\centering
\begin{tikzpicture}[n/.style={circle,draw,fill=white,inner sep=2pt,font=\small,minimum size=6mm}]
\node[n] (a) at (0,0) {9};\node[n] (b) at (.6,.9) {10};\node[n] (c) at (1.2,0) {11};
\draw (a)--(b)--(c)--(a);
\foreach \i in {12,...,14}{\node[n] (v\i) at ({1.2+.72*(\i-11)},0) {\i};}
\draw (c)--(v12)--(v13)--(v14);
\foreach \i/\j in {17/1,18/2,19/3,15/4,16/5}{\node[n] (v\i) at ({-.72*\j},0) {\i};}
\draw[blue!70!black,thick] (a)--(v17);
\draw (v17)--(v18)--(v19)--(v15)--(v16);
\end{tikzpicture}
\caption[Two odd arms on a triangle]{A $9$-prime labeling of $T_{3,5}$. The edge $9$--$17$ has difference eight, and the other arm uses consecutive labels.}
\label{fig:two-odd-triangle-labeling}
\end{figure}

\begin{theorem}[Complete classification for two distinct triangle roots]\label{uni:thm:twoarms}
For positive integers $r,s$, the graph $T_{r,s}$ is uniformly prime if and only if at least one of $r,s$ is odd.
\end{theorem}
\begin{proof}
If $r,s$ have opposite parity, exactly one of $a+r$ and $a+s$ is odd. Put the triangle on three consecutive labels starting at that odd integer. Assign the lower block to the corresponding path, moving downward from the first triangle vertex, and the upper block to the other path, moving upward from the last triangle vertex. Every path edge is consecutive and the triangle is pairwise coprime.

If both are even, say $r=2u,s=2v$, the order is $2u+2v+3$ and $\alpha(T_{r,s})\le u+v+1$, contradicting Theorem~\ref{uni:thm:alpha}.

Suppose both are odd. For even $a$, the same three-block construction works since $a+r$ is odd. For odd $a$ assume $r\le s$ by symmetry. Use $a,a+1,a+2$ for the triangle and attach one arm at $a+2$, labeling it consecutively by $a+3,\ldots,a+r+2$. The remaining interval
\[
 [a+r+3,a+r+s+2]
\]
starts odd and has odd length $s$. There is a power of two $P$ in $[r+3,r+s+2]$: the least power of two at least $r+3$ is at most $2r+2$, since if $r+3$ is not itself a power the preceding power is at most $r+1$. Also $r+s+2\ge2r+2$. Thus $a+P$ is in the remaining interval and is coprime to $a$. If $s=1$ it is the sole remaining label. Otherwise Theorem~\ref{thm:interval-hamiltonicity} supplies a Hamiltonian cycle on the remaining interval, which can be opened into a path beginning at $a+P$. Join its first vertex to $a$ on the triangle. This gives the desired labeling at two distinct roots, as illustrated in Figure~\ref{fig:two-odd-triangle-labeling}.
\end{proof}

\begin{corollary}[Two templates for equal dyadic arms]\label{uni:thm:powers}
For $d=2^h$ with $h\ge1$, $\tau(T_{d-1,d-1})=2$.
\end{corollary}
\begin{proof}
Put $d=2^h$. If $a$ is even, label the triangle $a+d-1,a+d,a+d+1$ and the two paths by the consecutive lower and upper blocks, respectively. If $a$ is odd, label the triangle $a,a+d,a+2d$, and attach the two paths at the first and third triangle vertices, using $a+1,\ldots,a+d-1$ and $a+2d-1,\ldots,a+d+1$, respectively. The triangle labels in the latter case are pairwise coprime because $d$ is a power of two and $a$ is odd; all path edges are consecutive. A single template cannot cover a cycle, since every difference would have to be one.
\end{proof}

\section{Unicyclic graphs with exactly two leaves}\label{nav:sec:two-leaf-unicyclic}
The preceding section settles the case of two paths at distinct vertices of a triangle. We now treat the structural alternatives for two leaves on a general unicyclic graph. Diefenderfer et al.~\cite{DiefenderferEtAl2015,DiefenderferEtAl2016} give ordinary prime labelings for families of unicyclic graphs. For comparison, AbuGhneim and Abughazaleh~\cite{AbuGhneimAbughazaleh2027} construct ordinary prime labelings for cycles with two pendant paths attached at every cycle vertex. Here there are exactly two leaves, and we require labelings over every starting interval.

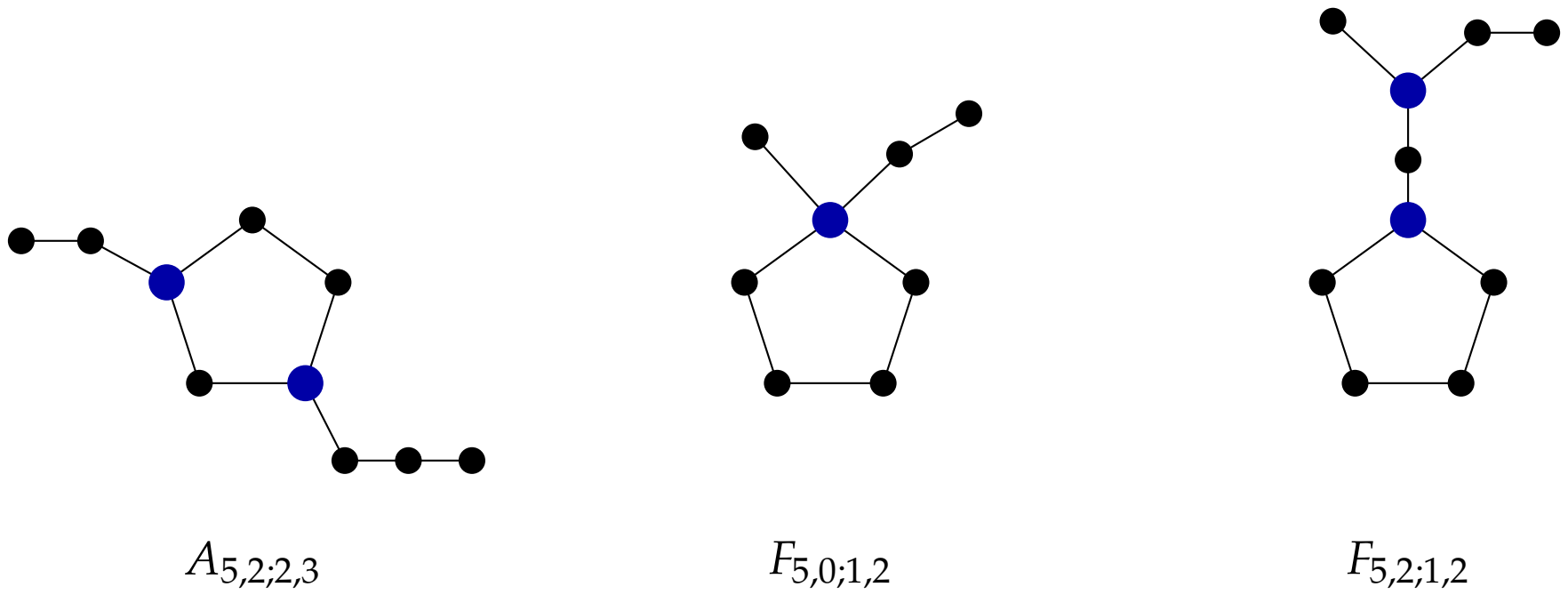
\begin{figure}[htbp]
\centering
\begin{tikzpicture}[scale=.86, every node/.style={font=\small},dot/.style={circle,fill=black,inner sep=2pt},root/.style={circle,fill=blue!65!black,inner sep=2.7pt}]
\foreach \x in {0,5,10}{
  \begin{scope}[xshift=\x cm]
  \foreach \i in {0,...,4}{\coordinate (v\i) at ({90+72*\i}:0.78);}
  \draw (v0)--(v1)--(v2)--(v3)--(v4)--(v0);
  \foreach \i in {0,...,4}{\node[dot] at (v\i) {};}
  \ifnum\x=0
    \draw (v1)--(-1.4,.6)--(-2,.6);
    \draw (v3)--(.8,-1.3)--(1.35,-1.3)--(1.9,-1.3);
    \foreach \p in {(-1.4,.6),(-2,.6),(.8,-1.3),(1.35,-1.3),(1.9,-1.3)}{\node[dot] at \p {};}
    \node[root] at (v1) {};\node[root] at (v3) {};
    \node at (0,-2.2) {$A_{5,2;2,3}$};
  \else\ifnum\x=5
    \draw (v0)--(-.65,1.5);\draw (v0)--(.6,1.35)--(1.2,1.7);
    \foreach \p in {(-.65,1.5),(.6,1.35),(1.2,1.7)}{\node[dot] at \p {};}
    \node[root] at (v0) {};
    \node at (0,-2.2) {$F_{5,0;1,2}$};
  \else
    \draw (v0)--(0,1.3)--(0,1.9);
    \draw (0,1.9)--(-.65,2.5);\draw (0,1.9)--(.6,2.4)--(1.2,2.4);
    \foreach \p in {(0,1.3),(-.65,2.5),(.6,2.4),(1.2,2.4)}{\node[dot] at \p {};}
    \node[root] at (v0) {};\node[root] at (0,1.9) {};
    \node at (0,-2.2) {$F_{5,2;1,2}$};
  \fi\fi
  \end{scope}}
\end{tikzpicture}
\caption[Three two-leaf unicyclic forms]{Two leaves arise from distinct cycle roots (left), a common cycle root (center), or a branch vertex off the cycle (right).}
\label{fig:two-leaf-unicyclic-forms}
\end{figure}

\begin{definition}[Distinct-root and fork two-leaf graphs]\label{def:two-leaf-forms}
Let $A_{m,d;r,s}$ denote a cycle $C_m$ with pendant paths of positive lengths $r,s$ at distinct cycle vertices at cyclic distance $d$, where $1\le d\le\lfloor m/2\rfloor$. Let $F_{m,\ell;r,s}$ denote a cycle $C_m$ with a stem of length $\ell\ge0$ from one cycle vertex to a branch vertex, followed by two paths of positive lengths $r,s$ from the branch vertex. For $\ell=0$ the branch vertex belongs to the cycle.
\end{definition}
Figure~\ref{fig:two-leaf-unicyclic-forms} illustrates the three possible shapes.

\begin{definition}[Independence-admissible graphs]\label{def:independence-admissible}
A graph of order $N$ is independence-admissible if $\alpha(G)\ge\lceil N/2\rceil$. This is a necessary condition for uniform primality by Theorem~\ref{uni:thm:alpha}, not a general sufficiency criterion. The orders of the two-leaf forms in Definition~\ref{def:two-leaf-forms} are $m+r+s$ and $m+\ell+r+s$, respectively.
\end{definition}

\begin{proposition}[Structure and exact independence numbers]\label{prop:two-leaf-alpha}
Every connected unicyclic graph with exactly two leaves has one of the two forms in the definition. Their independence numbers are
\begin{align*}
\alpha(A_{m,d;r,s})={}&\lfloor m/2\rfloor+\lceil r/2\rceil+\lceil s/2\rceil
 -\mathbf1_{\{m\text{ even},\ r,s,d\text{ odd}\}},\\
\alpha(F_{m,\ell;r,s})={}&\lfloor m/2\rfloor+\lfloor\ell/2\rfloor+
 \lceil r/2\rceil+\lceil s/2\rceil
 +\mathbf1_{\{\ell\text{ odd},\ r,s\text{ even}\}}.
\end{align*}
Consequently the necessary independence condition of Theorem~\ref{uni:thm:alpha} is equivalent to the following:
\begin{enumerate}
\item For $A$, either $m$ is even or at least one of $r,s$ is odd.
\item For $F$ with $m$ even the condition always holds. For $m$ odd and $\ell$ even it holds exactly when at least one of $r,s$ is odd; for $m$ and $\ell$ odd it holds exactly when the two arm lengths have the same parity.
\end{enumerate}
\end{proposition}
\begin{proof}
The degree sum in a connected unicyclic graph gives
$\sum_{\deg(v)\ge3}(\deg(v)-2)=2$. Deleting the cycle edges leaves trees rooted on the cycle. Thus the two excess degree units occur either at two distinct cycle roots, at one cycle root of degree four, or at a cycle root and a branch vertex of degree three off the cycle. This gives precisely the asserted forms.

A path of length $t$ external to a selected cycle or branch root contributes at most $\lfloor t/2\rfloor$ independent vertices; at an unselected root it contributes $\lceil t/2\rceil$. For $A$ with an odd cycle, deleting both roots leaves two paths on $d-1$ and $m-d-1$ vertices. Their maximum independent sets together have size $(m-1)/2$, so both roots may be avoided at no loss. For an even cycle, its only maximum independent sets are its two alternating vertex classes. One can avoid all roots that carry odd paths unless both paths are odd and the two roots belong to opposite classes. In that exceptional case a maximum cycle set loses one in the arm contribution, and a smaller cycle set loses at least one in its own size. This proves the formula for $A$.

For $F$, first suppose $\ell\ge1$. We can avoid the cycle root in a maximum independent set of the cycle, and removing the constraint from that root can only improve the external contribution. Excluding the branch vertex gives $\lfloor\ell/2\rfloor+\lceil r/2\rceil+\lceil s/2\rceil$ external vertices. Including it changes this number by $(\ell\bmod 2)-(r\bmod 2)-(s\bmod 2)$: the stem contribution including the branch is $1+\lceil(\ell-2)/2\rceil$. Taking the larger gives the formula. For $\ell=0$ simply avoid the common cycle root. Comparing these formulas with $\lceil |V|/2\rceil$ gives the three parity conditions.
\end{proof}

\subsection{Forks on odd cycles with an even stem}

\begin{lemma}[A long odd interval can start at a prescribed vertex]\label{lem:odd-interval-path}
Every interval of odd length $s$ starting at an odd integer has a coprime Hamiltonian path starting at any specified element of the interval.
\end{lemma}
\begin{proof}
For $s=1$ there is nothing to prove. Otherwise rotate a Hamiltonian cycle supplied by Theorem~\ref{thm:interval-hamiltonicity} to start at the specified element and delete its closing edge.
\end{proof}

\begin{lemma}[Odd-start labelings for common branches]\label{lem:odd-start-common}
Let $m$ be odd, $\ell\ge0$ even, and $r,s$ odd positive integers. The graph $F_{m,\ell;r,s}$ admits coprime labelings on all odd-start intervals.
\end{lemma}
\begin{proof}
Assume $r\le s$. Starting at an odd $a$, label the cycle on $[a,a+m-1]$ with its root at the last label. Label the stem consecutively, ending at the odd branch label $b=a+m+\ell-1$. Label the $r$-arm consecutively from $b+1$ through $b+r$. The remaining interval $[b+r+1,b+r+s]$ has odd start and odd length. The least power of two at least $r+1$ lies in $[r+1,2r]\subseteq[r+1,r+s]$. Thus the branch can join its corresponding label in this interval, and Lemma~\ref{lem:odd-interval-path} labels the remaining arm from that label. This argument uses no prime-power assumption on $m+\ell$.
\end{proof}

\begin{lemma}[Two pairs of consecutive residues]\label{lem:four-residue-pairs}
For $m\ge2$ and integer $\Delta$, consider the four offsets
\[
 0,\quad \Delta-1,\quad \Delta,\quad -1.
\]
For every integer $b$ at least one of these offsets added to $b$ is coprime to $m$ if and only if one of the following holds, where $k$ counts the distinct prime divisors of $m$.
\begin{enumerate}
\item \(k=1\);
\item \(k=2\), with prime divisors \(p,q\), provided
\((\Delta\bmod p,\Delta\bmod q)\) is none of
\((0,0),(1,-1),(-1,1)\), with entries read modulo their primes;
\item \(k=3\) and \(\gcd(\Delta(\Delta-1)(\Delta+1),m)=1\).
\end{enumerate}
\end{lemma}
\begin{proof}
Each prime divisor $p$ can exclude the columns in any one residue class modulo $p$ by the choice of $-b$. These choices are independent by the Chinese remainder theorem.
Number the columns from left to right. A prime can exclude at most two, since
columns \(1,4\) and \(2,3\) are consecutive pairs modulo that
prime. A double exclusion is possible precisely for the pairs
\[
\begin{array}{c|l}
 \Delta\bmod p &\text{possible pairs}\\\hline
 0&\{1,3\},\ \{2,4\}\\
 1&\{1,2\}\\
 -1&\{3,4\}
\end{array}
\]
where the last two lines both apply if \(p=2\) and \(\Delta\)
is odd. Two primes can exclude everything exactly when they can
choose complementary pairs. Three suffice exactly when one can
exclude a pair. Four or more always suffice, assigning one prime
per column.
\end{proof}

\begin{theorem}[Middle placements for odd cycle--stem length]\label{thm:prime-power-fork}
Suppose $m$ is odd, $\ell$ even and $D=m+\ell$. If $D$ is a prime power, $F_{m,\ell;r,s}$ is uniformly prime exactly when at least one arm is odd. More generally, for two odd arms the graph is uniformly prime whenever Lemma~\ref{lem:four-residue-pairs} holds with modulus $D$ and $\Delta=s-r$. This last criterion is exact for coverage of even starts by the four middle placements below.
\end{theorem}
\begin{proof}
Two even arms fail by Proposition~\ref{prop:two-leaf-alpha}. Put one arm of length $k\in\{r,s\}$ below the core and the other above it. Write $b=a+k$ and require $b$ odd. Run the arms consecutively away from the core $[b,b+D-1]$. Place the branch at either endpoint and run the stem toward the cycle at the opposite end. Since $\ell$ is even, the cycle block starts odd in either orientation. Its endpoint next to the stem can be assigned to the cycle root, also when the branch itself is that root.

The nearer arm joins consecutively. The other edge has difference $D$, with lower label $b$ or $b-1$ according as the branch is first or last. For a prime power at least one works. Mixed arm parities always allow a choice of $k$ making $b$ odd.

For two odd arms, odd starts follow from Lemma~\ref{lem:odd-start-common}. At even starts both orders are available. Relative to $a+r$, the four lower labels have offsets $0,-1,\Delta,\Delta-1$. Since $D$ is odd, the even starts realize every residue modulo $D$. The lemma now gives both sufficiency and the claimed converse for these placements.
\end{proof}

For example, $D=15$ and $s-r=2$ satisfy the two-prime criterion. If $s-r=0$, both primes can together exclude the two distinct offsets. This obstruction concerns only the indicated placements.

\begin{corollary}\label{cor:two-leaf-triangles}
Every unicyclic graph with a triangle as its unique cycle, two leaves, and both leaves reached by paths attached directly to cycle vertices is uniformly prime exactly when at least one of the two path lengths is odd. This includes attachment at the same vertex as well as at distinct vertices. For every odd prime-power cycle length the same classification holds for attachment of both paths at a common vertex.
\end{corollary}
\begin{proof}
Apply Theorem~\ref{uni:thm:twoarms} for distinct triangle roots, and Theorem~\ref{thm:prime-power-fork} with $\ell=0$ for a common root.
\end{proof}

\begin{figure}[htbp]
\centering
\begin{tikzpicture}[scale=.92,n/.style={circle,draw,fill=white,inner sep=2pt,font=\small,minimum size=6mm}]
\node[n] (a) at (-1,0) {1};\node[n] (b) at (-.5,.8) {2};\node[n] (c) at (0,0) {3};
\node[n] (d) at (.7,0) {4};\node[n,fill=blue!10] (e) at (1.4,0) {5};
\draw (a)--(b)--(c)--(a);\draw (c)--(d)--(e);
\foreach \i in {6,...,10}{\node[n] (v\i) at ({1.4+.73*(\i-5)},.65) {\i};}
\draw (e)--(v6)--(v7)--(v8)--(v9)--(v10);
\foreach \i/\j in {13/1,14/2,15/3,16/4,17/5,11/6,12/7}{\node[n] (v\i) at ({1.4+.73*\j},-.65) {\i};}
\draw[blue!70!black,thick] (e)--(v13);
\draw (v13)--(v14)--(v15)--(v16)--(v17)--(v11)--(v12);
\end{tikzpicture}
\caption[A prime labeling of $F_{3,2;5,7}$]{The branch label $5$ connects to $13$ by a power-of-two difference. The long arm comes from an odd-interval Hamiltonian cycle with its closing edge deleted.}
\label{fig:prime-power-fork-labeling}
\end{figure}
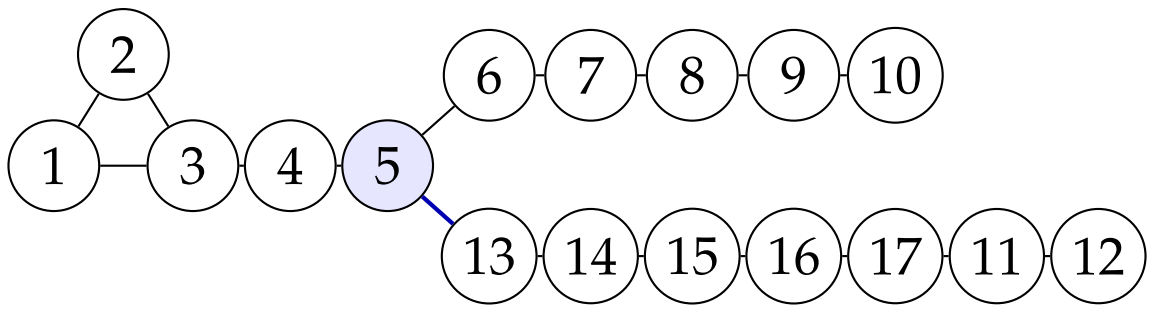

Figure~\ref{fig:prime-power-fork-labeling} gives a labeled example of the off-cycle branching construction.

\subsection{Middle blocks on even cycles and adjacent roots}
For odd cycle and odd stem the full classification follows from Theorem~\ref{thm:odd-stem-complete}. There is a useful refinement when the arms have equal parity and $r+1=p^h$ for a prime $p$. Orient the even-order interval to start odd, use its first $m$ labels for the cycle and continue consecutively to the last label $b$ before the branch. Order the remaining path from the $r$-arm leaf. The consecutive order works if $p\nmid b$. Otherwise reverse its first $r+1$ labels. The branch receives $b+1$ and the only jump joins $b+1$ to $b+r+2$, coprime since $p\mid b$. Thus at most one edge outside the cycle needs a nonunit difference.

\begin{theorem}[Dyadic cycle--stem length on an even cycle]\label{thm:dyadic-fork}
Suppose $m\ge4$ is even and $m+\ell$ is a power of two. Put $Q=Q_m$. The two arm orders with the odd branch endpoint chosen as below cover every start exactly when
\[
\begin{cases}
s-r\not\equiv 0,\pm(m-1)\pmod Q,&r\equiv s\pmod2,\\
s-r+\ell,\ s-r-\ell\not\equiv 0,\pm(m-1)\pmod Q,&r\not\equiv s\pmod2,
\end{cases}
\]
In these cases $F_{m,\ell;r,s}$ is uniformly prime.

\end{theorem}
\begin{proof}
Let $D=m+\ell$. Place the core of length $D$ between the two arm blocks, trying each arm as the initial block. If this block has length $k$ ($k=r$ or $s$), the core starts at $b=a+k$. If $b$ is odd, put the branch at $b$, give the stem its consecutive labels towards the right, and put the cycle on the last $m$ labels of the core, starting at $b+\ell$. If $b$ is even, put the cycle on the first $m$ labels, beginning at $b$, and the consecutive stem up to the branch $b+D-1$. In either case one arm joins the branch consecutively; the other joins by a difference of $D$ between two odd labels. The only requirement is the Hamiltonicity of the cycle block.

The two candidate cycle starts are $c_k=a+k+\ell\mathbf1_{\{a+k\text{ odd}\}}$ for $k=r,s$. Theorem~\ref{thm:interval-hamiltonicity} says that a block fails precisely for starts $0$ or $-(m-1)$ modulo $Q$. The difference $c_s-c_r$ is $s-r$ if the arms have the same parity and is one of $s-r\pm\ell$ otherwise. By hypothesis both starts cannot be bad. Use the successful block. Conversely, fix the starting parity giving a forbidden difference. As $a$ varies with this parity, $c_r$ runs through all classes modulo the odd number $Q$. The forbidden differences are exactly the differences of the two bad residues, so both blocks fail at some start of this parity.

\end{proof}

\begin{theorem}[Adjacent cycle roots]\label{thm:adjacent-roots}
The two natural middle-block orders cover every start for $A_{m,1;r,s}$ exactly when $m-1=p^h$ for a prime $p$ and $p\nmid s-r$. In these cases $\tau(A_{m,1;r,s})=2$.
\end{theorem}
\begin{proof}
Order the cycle consecutively from $a+r$ or $a+s$, attaching the arms consecutively at the two ends. Only the closing edge matters, so the tests are coprimality of $a+r$ or $a+s$ to $m-1$. For a single prime divisor the two forbidden classes are disjoint precisely as stated. For distinct prime divisors $p,q$, impose $a\equiv-r\pmod p$ and $a\equiv-s\pmod q$ simultaneously. Both orders fail. The cycle excludes a single universal template.
\end{proof}

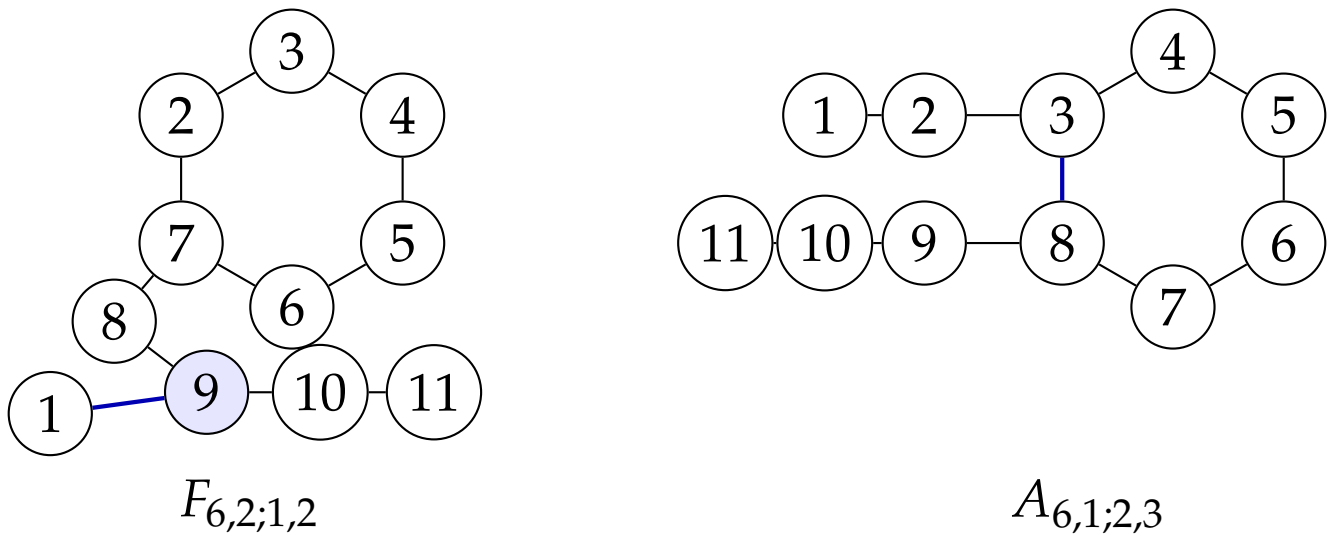
\begin{figure}[htbp]
\centering
\begin{tikzpicture}[scale=.94,n/.style={circle,draw,fill=white,inner sep=2pt,font=\small,minimum size=5.5mm}]
\begin{scope}
\foreach \i/\ang in {2/150,3/90,4/30,5/-30,6/-90,7/-150}{\node[n] (v\i) at (\ang:.9) {\i};}
\draw (v2)--(v3)--(v4)--(v5)--(v6)--(v7)--(v2);
\node[n] (v8) at (-1.25,-1) {8};
\node[n,fill=blue!10] (v9) at (-.6,-1.5) {9};
\draw (v7)--(v8)--(v9);
\node[n] (v1) at (-1.7,-1.65) {1};\draw[blue!70!black,thick] (v9)--(v1);
\node[n] (v10) at (.2,-1.5) {10};\node[n] (v11) at (1,-1.5) {11};\draw (v9)--(v10)--(v11);
\node[font=\small] at (-.3,-2.3) {$F_{6,2;1,2}$};
\end{scope}
\begin{scope}[xshift=6.2cm]
\foreach \i/\ang in {3/150,4/90,5/30,6/-30,7/-90,8/-150}{\node[n] (w\i) at (\ang:.9) {\i};}
\draw (w3)--(w4)--(w5)--(w6)--(w7)--(w8);
\draw[blue!70!black,thick] (w8)--(w3);
\node[n] (w2) at (-1.75,.45) {2};\node[n] (w1) at (-2.45,.45) {1};
\draw (w3)--(w2)--(w1);
\node[n] (w9) at (-1.75,-.45) {9};\node[n] (w10) at (-2.45,-.45) {10};\node[n] (w11) at (-3.15,-.45) {11};
\draw (w8)--(w9)--(w10)--(w11);
\node[font=\small] at (-.6,-2.3) {$A_{6,1;2,3}$};
\end{scope}
\end{tikzpicture}
\caption[Dyadic forks and adjacent-root labelings]{Left: a cycle--stem core of length eight, with the edge $9$--$1$ joining odd labels. Right: adjacent cycle roots are the endpoints of the consecutive cycle block, whose closing edge has difference five. Both labelings are 1-prime.}
\label{fig:dyadic-and-adjacent}
\end{figure}

Figure~\ref{fig:dyadic-and-adjacent} illustrates the two core constructions.

\chapter{Rooted extensions and branch grafts}\label{nav:chap:grafts}

\section{Root access and finite cores for two-leaf graphs}\label{nav:sec:two-leaf-extension}
A long pendant path can absorb a whole interval once its first label is coprime to the attachment label. We first quantify how much freedom is needed at the attachment. For short paths we instead prescribe one or both leaf labels and extend them consecutively.

\begin{definition}[Accessible root labels]\label{def:root-access}
For a rooted graph $(H,v)$ of order $M$ and a specified interval $I$ of length $M$, a label $x\in I$ is accessible at $v$ if there exists a coprime bijective labeling of $H$ on $I$ assigning $x$ to $v$. Two-label root flexibility means that at least two distinct labels are accessible at $v$ in every such positive interval. The two labels may depend on the interval.
\end{definition}

\begin{definition}[Signed intervals and reflection]\label{def:signed-interval}
A signed interval is a consecutive integer interval entirely within the positive integers or entirely within the negative integers. Signed reflection sends $[a,b]$ to $[-b,-a]$ and replaces each label $x$ by $-x$. It preserves coprimality and parity, and exchanges the numerical order of the labels. A coprime labeling on a negative signed interval is interpreted using absolute greatest common divisors.
\end{definition}

\subsection{Two ways to enter a long arm}
For $M\ge3$ write
\[
 P(M)=\min\{p>M:p\text{ prime}\},\qquad
 D(M)=2^{\lfloor\log_2(M-2)\rfloor}.
\]
The first quantity controls a common prime jump from two possible root labels. The second measures the largest gap between consecutive powers of two relevant to an odd root.

\begin{lemma}[Long-arm extension by root access]\label{lem:flexible-long-arm}
Attach a path of length $s\ge1$ at the root of a graph $H$ of order $M\ge3$.
\begin{enumerate}
\item If the root has two-label flexibility and $s\ge P(M)$, the extension is uniformly prime for even $s$ or odd $M$. For even $M$ and odd $s$ it admits coprime labelings on all odd-start intervals.
\item Suppose $M$ and $s$ are odd and every even-start core interval admits a coprime labeling with an odd root. Then $s\ge D(M)-1$ suffices for uniform primality.
\end{enumerate}
\end{lemma}
\begin{proof}
Use the first $M$ labels of a signed interval starting at $a$ for the core and write $J=[a+M,a+M+s-1]$. For odd $s$ we want $J$ to start odd. When $M$ is odd, reflection permits an even start $a$ since the full order is even. Negating the odd-order core preserves its starting parity. When $M$ is even we use the given odd start. Lemma~\ref{lem:odd-interval-path} then allows any prescribed first label in $J$.

For even $s$ in part 1, we have $s\ge6$. The first and last blocks of length $s$ have four distinct endpoints since $s\ge P(M)+1\ge M+2$. By~\eqref{eq:tadpole-primorial}, $Q_s>2s-1>M+s-1$, so at most one endpoint is a multiple of $Q_s$. By Theorem~\ref{thm:interval-hamiltonicity} we may orient the interval with $J$ Hamiltonian, again allowing any first label.

In part 1 let $q=P(M)$. For either accessible label $x$ the point $x+q$ belongs to $J$. The two labels differ by less than $q$, so at least one is coprime to $q$. Use that labeling and start the arm at $x+q$. Bertrand's postulate gives $P(M)<2M$.

In part 2 take the odd root label $x$. The available differences form $[L,L+s-1]$ with $L=a+M-x$ even and $2\le L\le M-1$. If $L$ is a power of two, use it. Otherwise let $h$ be the largest power of two below $L$. Then $h\le D(M)$ and $L\ge h+2$, so $2h-L\le D(M)-2\le s-1$. The jump $2h$ is available and coprime to $x$.
\end{proof}

\begin{remark}[Sharpness for a prescribed odd root]
For $D=D(M)\ge4$, the starting difference $L=D+2$ is possible numerically since $D$ is even and $M$ odd, with $D\le M-3$. For $1\le s<D-1$ the interval $[L,L+s-1]$ lies strictly between $D$ and $2D$. Choose an arbitrarily large odd $x$ divisible by an odd prime factor of each difference, and set $a=x+L-M$. Then $a$ is even, $x$ lies in the core interval, and no label of $J$ is coprime to $x$. Thus the bound is sharp for entry from an arbitrary prescribed odd label in this orientation. A different root label or placement may still work.
\end{remark}

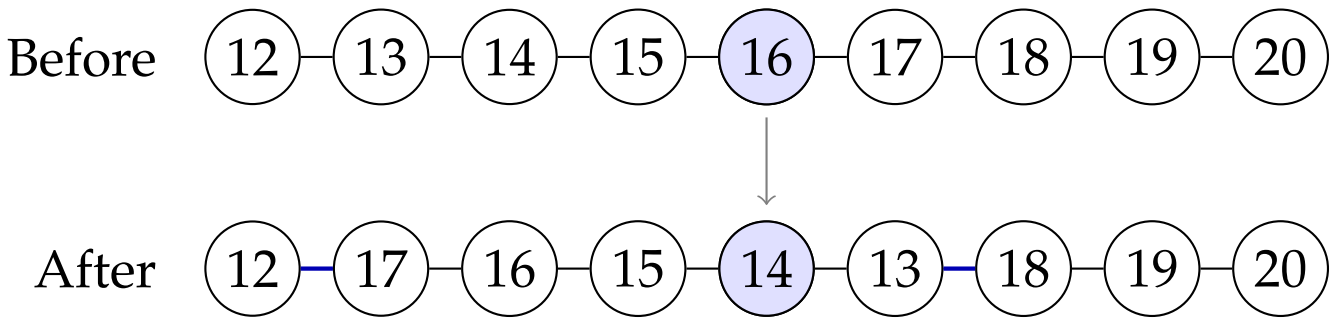
\begin{figure}[htbp]
\centering
\begin{tikzpicture}[n/.style={circle,draw,fill=white,inner sep=2pt,font=\small,minimum size=6mm}]
\foreach \i in {12,...,20}{\node[n] (v\i) at ({.85*(\i-12)},.9) {\i};}
\draw (v12)--(v13)--(v14)--(v15)--(v16)--(v17)--(v18)--(v19)--(v20);
\node[n,fill=blue!12] at (v16) {16};
\foreach \i/\j in {12/0,17/1,16/2,15/3,14/4,13/5,18/6,19/7,20/8}{\node[n] (w\i) at ({.85*\j},-.5) {\i};}
\draw (w12)--(w17)--(w16)--(w15)--(w14)--(w13)--(w18)--(w19)--(w20);
\draw[blue!70!black,thick] (w12)--(w17);\draw[blue!70!black,thick] (w13)--(w18);
\node[n,fill=blue!12] at (w14) {14};
\draw[->,gray] (3.4,.5)--(3.4,-.08);
\node[font=\small,anchor=east] at (-.5,.9) {Before};
\node[font=\small,anchor=east] at (-.5,-.5) {After};
\end{tikzpicture}
\caption[Changing a rooted path label by a local reversal]{Reversing the block $13,14,15,16,17$ changes the label at the fixed distinguished vertex from $16$ to $14$. Both boundary edges have difference five and retain coprimality.}
\label{fig:root-reversal}
\end{figure}

\begin{lemma}[Local reversal on a consecutive path]\label{lem:root-reversal}
Suppose that a path segment in a coprime labeling has consecutive labels in monotone order, including at least three vertices on either side of a distinguished internal vertex with label $x$. Assume that all incident edges of the vertices in this segment, other than edges of the path, are absent; any path edges just outside the segment are consecutive if present. Then a coprime labeling can be obtained in which the distinguished vertex has label $x+2$ or $x-2$, with all labels outside the segment unchanged.
\end{lemma}
\begin{proof}
Work in increasing signed coordinates, negating labels if needed. In the segment consider reversing the five labels beginning at $u=x-1$ or $u=x-3$. Within the reversed block the edges remain consecutive. The two possible boundary edges have difference five, and their coprimality follows if $u$ is neither $0$ nor $1$ modulo five (a missing boundary edge causes no constraint). The two choices of $u$ differ by two, so at least one satisfies this condition. The reversal changes the distinguished label to $2u+4-x=x+2$ or $x-2$ respectively. Figure~\ref{fig:root-reversal} shows an example.
\end{proof}

\begin{theorem}[Long arms on cycles and stems]\label{thm:two-leaf-even-cycles}
The following bounds hold for the two forms of Definition~\ref{def:two-leaf-forms}.
\begin{enumerate}
\item For even $m$ and odd $r,s$, the graph $A_{m,d;r,s}$ is uniformly prime if $d$ is even and $s\ge D(m+r)-1$. Likewise $F_{m,\ell;r,s}$ is uniformly prime if $\ell$ is even and $s\ge D(m+\ell+r)-1$.
\item For $A_{m,d;r,s}$ suppose $d<m/2$ and either $m$ is even or $r$ is odd. Put $M=m+r$.
\item For $F_{m,\ell;r,s}$ suppose $\ell\ge4$, $r\ge3$, and put $t=\ell+r$, $M=m+t$. Assume either that $m,t$ are odd or that $m$ is even and $t\not\equiv0,\pm(m-1)\pmod{Q_m}$.
\end{enumerate}
In parts 2 and 3 assume $s\ge P(M)$. The graph is uniformly prime if $s$ is even or $M$ is odd. For even $M$ and odd $s$ it admits coprime labelings on every odd-start interval.
\end{theorem}
\begin{proof}
In part 1 use the tadpole $U_{m,t}$ with $t=r$ or $t=\ell+r$. It is uniformly prime by Theorem~\ref{thm:tadpole-classification}. On even starts the $(m+t+1)/2$ even labels must occupy $m/2$ cycle vertices and $(t+1)/2$ external path vertices. The latter form the unique maximum independent set of the odd path, occupying exactly its odd positions. Hence the attachment is odd and both cycle and tail alternate. The prescribed second root or stem endpoint is odd, as required by Lemma~\ref{lem:flexible-long-arm}(2).

For part 2 the tadpole $U_{m,r}$ is uniformly prime by the same classification. Cycle reflection fixes the first attachment and exchanges the two vertices at distance $d$, giving two accessible labels at the second attachment.

For part 3 label $U_{m,t}$ with consecutive tail edges by Theorem~\ref{thm:tadpole-classification} for odd $m$ and Corollary~\ref{cor:tadpole-exception-density} for even $m$. For $m=4$ the congruences reduce to $3\nmid t$. At distance $\ell$ there are at least three external vertices on each side, so Lemma~\ref{lem:root-reversal} supplies the second label. Apply Lemma~\ref{lem:flexible-long-arm}(1) in both cases.
\end{proof}

\subsection{Terminal extension and the parity of the core}\label{subsec:parity-terminal}
\begin{lemma}[Terminal extension]\label{lem:two-leaf-terminal}
Let $u,v\ge0$. To extend two specified pendant paths by $u,v$ edges on a full interval starting at $a$, it suffices to label the core on the interval left after deleting the first $u$ and last $v$ labels. Require the first leaf at the lower endpoint if $u>0$ and the second at the upper endpoint if $v>0$. A core construction valid on starts of parity $\epsilon$ therefore applies whenever $a+u\equiv\epsilon\pmod2$.
\end{lemma}
\begin{proof}
Append the reserved labels in decreasing order on the first path and increasing order on the second. Every new edge has difference one.
\end{proof}

An unrestricted two-terminal property fails for odd cycles, as Proposition~\ref{prop:odd-cycle-terminal-obstruction} explains for distinct roots. There is an additional numerical obstruction even when only one starting parity is demanded: for a fork of cycle--stem size fifteen with two arms of length one, prescribing both extremes of $[2184,2200]$ to the leaves is impossible. The odd candidates for the branch have a common prime divisor with at least one of $2184=2^3\cdot3\cdot7\cdot13$ and $2200=2^3\cdot5^2\cdot11$, and every even candidate shares the divisor two. We avoid this restriction by changing the parities of the core arms, rather than insisting that the core itself be uniformly prime.

\begin{theorem}[Unbounded arms from parity-sensitive small cores]\label{thm:parity-terminal}
For every positive pair of arm lengths $r,s$ the following statements hold.
\begin{enumerate}
\item If $m$ is even and $m+\ell\le15$, then $F_{m,\ell;r,s}$ is uniformly prime. If $m$ is even and $m\le14$, all $A_{m,d;r,s}$ are uniformly prime.
\item If $m$ is odd, $\ell$ even and $m+\ell\le15$, then $F_{m,\ell;r,s}$ is uniformly prime exactly when at least one of $r,s$ is odd.
\item If $m\le15$ is odd, every $A_{m,d;r,s}$ with opposite arm parities is uniformly prime. When both arms are odd and one has length one, it is uniformly prime; when both are odd and at least three, it has coprime labelings on every even-start interval.
\end{enumerate}
All statements for distinct roots allow every distance $1\le d\le\lfloor m/2\rfloor$.
\end{theorem}
\begin{proof}
The independent certificates in Appendix Section~\ref{app:two-leaf-certificates} establish the following properties for each of the indicated cycle or cycle--stem cores:
\begin{center}\small
\begin{tabular}{cccl}
\toprule
Cycle parity & Arm lengths & Start parity & Required leaf offsets\\
\midrule
even & $(1,1)$ & both & upper\\
even & $(2,2)$ & both & lower and upper\\
odd & $(1,1)$ & both & upper\\
odd & $(1,2)$ & even & lower and upper\\
odd & $(2,2)$ & odd & lower and upper\\
\bottomrule
\end{tabular}
\end{center}
For an even cycle there are $69$ allowed cycle--stem or cycle-distance parameter choices, and for odd cycles (with even stem in the fork case) there are $56$. The two even and three odd rows of the table give $306$ certificate types, comprising $18551$ permutations. All designated residue classes are covered.

For part 1 use the one-ended base if an arm has length one (interchange arms if necessary). Otherwise extend the two-ended base with lengths $(2,2)$ arbitrarily by Lemma~\ref{lem:two-leaf-terminal}.

For mixed parities on an odd cycle order the arms so that $r$ is odd and $s$ even, with the odd arm at the lower terminal. The full order is even, so signed reflection permits an even lower endpoint. Extend the $(1,2)$ base by $r-1,s-2$, both even, and apply Lemma~\ref{lem:two-leaf-terminal} with $\epsilon=0$. This establishes the mixed-parity assertions of parts 2 and 3.

For two odd arms with one of length one use the one-ended base as before. If both arms are at least three and the full interval starts even, use the $(2,2)$ core and insert $u=r-2$ labels below and $v=s-2$ above. Both counts are odd, so the core starts odd. Lemma~\ref{lem:two-leaf-terminal} with $\epsilon=1$ applies. In the common-branch case all remaining odd-start intervals are covered by Lemma~\ref{lem:odd-start-common}, which finishes part 2. For distinct roots we assert only the even-start property in this last case. The independence criterion of Proposition~\ref{prop:two-leaf-alpha} gives necessity wherever an equivalence is asserted.
\end{proof}
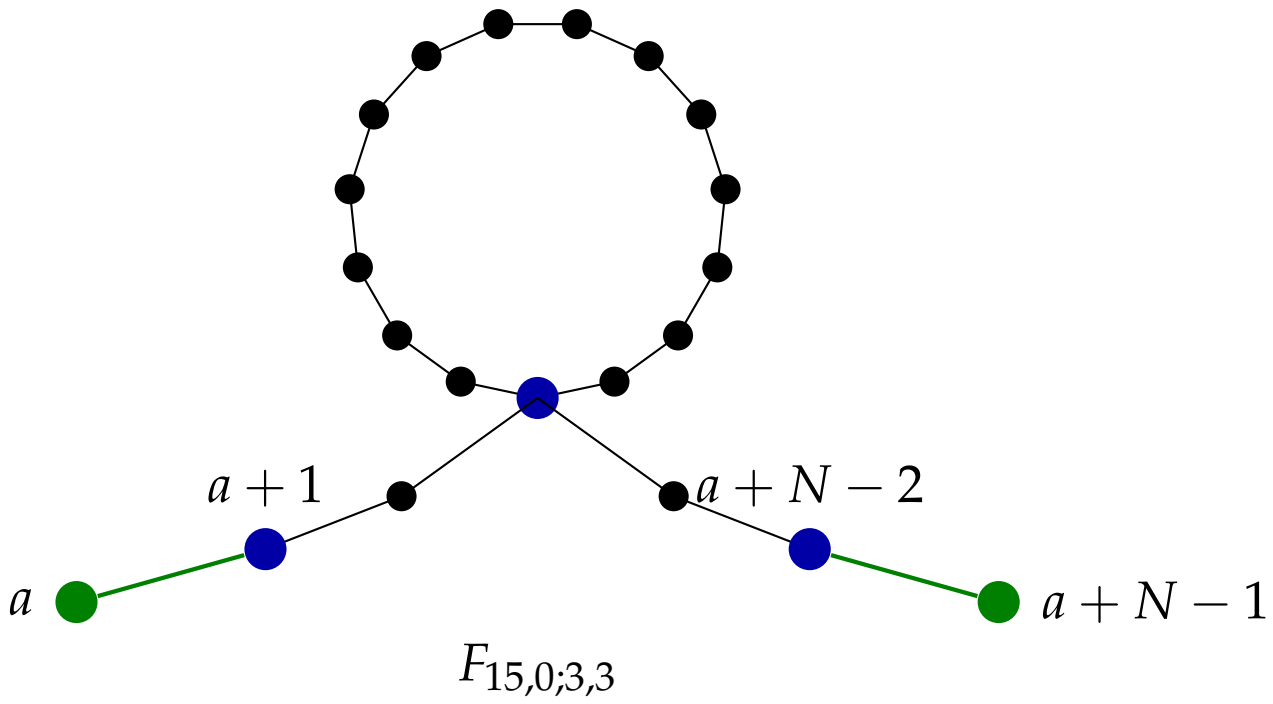
\begin{figure}[htbp]
\centering
\begin{tikzpicture}[font=\small,dot/.style={circle,fill=black,inner sep=2pt},old/.style={circle,fill=blue!65!black,inner sep=2.8pt},new/.style={circle,fill=green!50!black,inner sep=2.8pt}]
\foreach \i in {0,...,14}{\coordinate (v\i) at ({270+24*\i}:1.25);}
\foreach \i in {0,...,13}{\pgfmathtruncatemacro{\j}{\i+1}\draw (v\i)--(v\j);}\draw (v14)--(v0);
\foreach \i in {0,...,14}{\node[dot] at (v\i) {};}
\node[old] at (v0) {};\draw (v0)--(-.9,-1.9)--(-1.8,-2.25);\draw (v0)--(.9,-1.9)--(1.8,-2.25);
\node[dot] at (-.9,-1.9) {};\node[dot] at (.9,-1.9) {};\node[old,label=above:$a+1$] (L) at (-1.8,-2.25) {};\node[old,label=above:$a+N-2$] (R) at (1.8,-2.25) {};
\node[new,label=left:$a$] (LL) at (-3.05,-2.6) {};\node[new,label=right:$a+N-1$] (RR) at (3.05,-2.6) {};\draw[green!50!black,thick] (LL)--(L) (R)--(RR);
\node at (0,-3.05) {$F_{15,0;3,3}$};
\end{tikzpicture}
\caption[Changing both terminal parities by extension]{For even $a$, the core $F_{15,0;2,2}$ of order $19$ is used on the odd-start interval $[a+1,a+N-2]$ with $N=21$. Add the two green terminal vertices. The even-even-arm core need not be uniformly prime; its odd-start prescribed-terminal property suffices.}
\label{fig:parity-terminal-extension}
\end{figure}

\begin{theorem}[Complete finite-order classification]\label{thm:two-leaf-small}
For every connected unicyclic graph $G$ with exactly two leaves and $|V(G)|\le19$, the following equivalence holds:
\[
 G\text{ is uniformly prime}
 \quad\Longleftrightarrow\quad
 \alpha(G)\ge\left\lceil |V(G)|/2\right\rceil.
\]
\end{theorem}
\begin{proof}
Necessity follows from Theorem~\ref{uni:thm:alpha}. Enumerate the two forms in Proposition~\ref{prop:two-leaf-alpha} with $r\le s$. Of $2844$ parameter tuples, $2374$ pass the independence test. For odd $m$ and odd stem, Theorem~\ref{thm:odd-stem-complete} below settles $210$ of them independently by a branch graft. Of the rest, Theorem~\ref{thm:parity-terminal} settles $2031$.

More explicitly, write $B=m$ for distinct roots and $B=m+\ell$ for forks. After removing the odd-cycle odd-stem cases, retain only tuples with $B>15$ or with distinct roots, odd $m$ and both arms odd and at least three. These $133$ tuples have complete-period covers comprising $23000$ permutations, verified in Appendix Section~\ref{app:two-leaf-certificates}. This proves sufficiency.
\end{proof}

\section{The universal branch graft}\label{nav:sec:universal-graft}
The parity of the preceding label determines the construction. At an even boundary the branch can take the very next label. An odd boundary permits powers of two as jumps, and a prime reversal handles the remaining cases.

\begin{definition}[Tripods and branch grafts]\label{def:tripod-graft}
A tripod is a tree formed from three positive-length paths by identifying one endpoint of each at a single common vertex (the branch vertex). Its three paths are its legs. A branch graft at a specified vertex of a graph attaches a new branch vertex by one edge and then attaches two positive-length paths to that new branch vertex; all vertices added in the graft are distinct.
\end{definition}

\begin{lemma}[Odd-extreme branch interface]\label{lem:odd-branch-interface}
For arbitrary positive \(r,s\), a path of order \(M=r+s+1\)
can be labeled coprimely on any signed interval of that order
with the vertex separating its two arms at either specified odd
extreme, whenever such an extreme exists.
\end{lemma}
\begin{proof}
If \(M\) is odd, both endpoints are odd and one can open the
Hamiltonian cycle at the edge placing the specified label in the
required position. Otherwise name the odd arm \(r\) and the even
arm \(s\).
By signed reflection take the prescribed odd root to be the lower endpoint $b$ of $[b,C]$. If the interval is Hamiltonian, open the cycle at the edge that places $b$ at the prescribed internal position. Otherwise $Q_M$ divides $b$ or $C$, by Theorem~\ref{thm:interval-hamiltonicity}.

If $Q_M\mid b$, let the even arm run from $b+2$ consecutively to $b+s+1$. The first edge has difference two between odd labels. The odd arm starts at $b+1$ and, when $r>1$, continues at $b+s+2$ and then consecutively to $C$. The jump difference $s+1$ is odd and less than $M$, so every prime divisor of it divides $b$, not $b+1$.

If $Q_M\mid C$, note that $C$ is even. In offsets $i=C-\text{label}$, two distinct labels are coprime exactly when their offsets are coprime: any common prime divides their difference, is less than $M$, and divides $C$ (including the prime two). The root offset is $M-1$. For $r\ge3$, the odd arm, read from its leaf toward the root, is
\[
 0,1,r-1,r-2,\ldots,2,\quad M-1.
\]
The even arm runs from the root down through offsets $M-2,M-3,\ldots,r$. If $r=1$, assign offset $M-2$ to the odd leaf; read the even arm from its leaf toward the root as $0,1,M-3,M-4,\ldots,2,M-1$ when $s\ge4$, and as $0,1,3$ when $s=2$. The nonconsecutive edges use one or two against an odd number. Both constructions use every label exactly once.
\end{proof}

\subsection{Prime reversals and exceptional endpoints}\label{subsec:prime-reversal-grafts}

\begin{lemma}[Prime-length reversal]\label{lem:prime-reversal}
Let $b$ be an integer, $n=r+s+1$, and $j=r+1$. Label the path of order $n$ between the two leaves in increasing order by $b+1,\ldots,b+n$; the branch is at position $j$. For an odd prime $q$, let
\[
 u=\frac{p+j-q+1}{2},\qquad v=u+q-1,
\]
where $p$ is an integer of the same parity as $j$. Suppose $1\le u\le j\le v\le n$ and
\[
 \gcd(b,p)=1,\qquad q\nmid b+u-1,\qquad q\nmid b+u.
\]
Reversing the labels in positions $u,\ldots,v$ gives a coprime path labeling in which the branch receives $b+p$, coprime to the preceding label $b$.
\end{lemma}
\begin{proof}
The label offset at position $j$ after reversal is $u+v-j=p$. Within the reversed subpath all differences remain one. At its lower boundary, if present, the labels are $b+u-1,b+v$; at its upper boundary they are $b+u,b+v+1$. Both differences equal $q$, and the stipulated residues guarantee coprimality. Every label occurs once.
\end{proof}

\begin{lemma}[Odd shorter arm and odd boundary]\label{lem:dyadic-prime-reversal}
Let $b$ be odd and $1\le r\le s$ with $r$ odd. The path consisting of the two arms and the branch admits a coprime labeling on $[b+1,b+r+s+1]$ in which the branch is coprime to $b$ and the two leaves receive respectively $b+1$ and $b+r+s+1$.
\end{lemma}
\begin{proof}
Write $j=r+1$. For $j=2,4$ the consecutive labeling works because $j$ is a power of two. For even $j\ge34$ let $P$ be the largest power of two at most $j/4$, so $j/8<P\le j/4$. By Nagura's theorem~\cite{Nagura1952} there is an odd prime
\[
 j-P<q<j+P-2:
\]
indeed $j-P>25$ and $(6/5)(j-P)<j+P-2$, the latter following from $11P>j+10$. Take the three landing offsets $p=P,2P,4P$. For each, $2\le u\le j\le v<n$, since $q>j-P$, $q<j+P-2$, and $n\ge2j-1$. Also $q>3P$, so the three offsets are distinct modulo $q$.

The two prohibited residues in Lemma~\ref{lem:prime-reversal}, upon multiplication by two, amount to $2b+p+j-1\equiv0$ or $2b+p+j+1\equiv0\pmod q$. At most two of the three offsets are excluded. Every candidate $p$ is a power of two, hence coprime to the odd $b$. Apply Lemma~\ref{lem:prime-reversal}. For $6\le j\le32$ the following choices of $(P,q)$ have exactly the same required inequalities $2\le u\le j\le v<2j-1$ and distinct offsets modulo $q$ (the three offsets are again $P,2P,4P$):
\[
\begin{array}{c|rrrrrrr}
 j&6&8&10&12&14&16&18\\
 P&2&2&4&2&4&4&2\\
 q&5&7&7&11&11&13&17\\
\hline
 j&20&22&24&26&28&30&32\\
 P&8&8&8&8&8&8&4\\
 q&13&17&17&19&23&23&29
\end{array}
\]
These finite inequalities follow by substitution. In all cases the reversal is internal, so both leaf labels are unchanged.
\end{proof}

\begin{lemma}[Exact starts at an exceptional endpoint]\label{lem:normalized-mixed-path}
Let $n\ge4$ be even. A coprime Hamiltonian path on $[0,n-1]$ from $Y$ to $0$ exists exactly for $2\le Y\le n-1$. It can alternate parity exactly when $Y$ is odd in this range. Consequently, if $Q_n\mid z$, the alternating paths transfer to either interval with endpoint $z$ by $i\mapsto z\pm i$.
\end{lemma}
\begin{proof}
The only neighbor of zero is one, so one cannot start the path. For $2\le Y\le n-1$ take
\[
 Y,Y-1,\ldots,2,\qquad n-1,n-2,\ldots,Y+1,\qquad 1,0,
\]
omitting the middle run when empty. The only possible jumps join $2$ to the odd number $n-1$ and $Y+1$ to $1$. The path alternates for odd $Y$, which is necessary since the endpoints must have opposite parity. After translation or reflection, any common odd prime on an edge divides its difference, hence is below $n$ and divides $z$. It would therefore divide both original offsets. Alternation excludes two.
\end{proof}

\begin{lemma}[Complementary placements for an even shorter arm]\label{lem:even-arm-reversal}

Let $r\le s$ be positive with $r$ even. If $s$ is even or $b$ is odd, the arm path on $[b+1,b+r+s+1]$ admits a coprime labeling with its branch coprime to the integer $b$.

\end{lemma}
\begin{proof}
Put $j=r+1$, $n=r+s+1$, and $u=(j+1)/2=r/2+1$. If $j$ is a prime power, first try the consecutive labeling; if its branch label is not coprime to $b$, reverse the first $j$ labels. The new branch label is $b+1$ and the sole nonconsecutive path edge has difference $j$, whose prime factor divides $b$ but not $b+1$. This includes all even $r\le12$. Hence assume $r\ge14$.

Write $J=[b+r+2,b+r+s+1]=[d,c]$. If $s$ is even and $Q_s\mid d$, choose an odd prime

\[
 u+1<q'<r.
\]
For $r\ge48$ this follows from Nagura at $x=r/2+2$; for $r=14,16,\ldots,46$ one can take in order
\[
 11,11,13,13,17,17,17,17,19,19,23,23,23,23,29,29,29.
\]
Here $q'<s$ and $q'\mid d$, so $b\equiv-2u\pmod {q'}$. As $u+1<q'<2u$, neither $2u$ nor $u,u+1$ is divisible by $q'$. In Lemma~\ref{lem:prime-reversal} take $p=q=q'$; its starting position is precisely $u$. The branch lies within the reversal, which ends before position $n$. The three required nondivisibilities hold, proving the result in this case.

In all remaining cases choose an odd prime $r+1<q\le 3r/2+1$. Apply Nagura at $r+1$ for $r\ge26$ and take $17,19,23,23,29,29$ respectively for $r=14,16,\ldots,24$. If $q\mid b+1$, apply Lemma~\ref{lem:prime-reversal} with $p=q$. The reversal begins at $u$, contains $j$ and ends at $u+q-1\le n$. The two boundary residues are $u-2,u-1$ modulo $q$, both nonzero, and $q\nmid b$.

Otherwise place $b+1$ at the branch, use the next $r$ labels in order on the short arm and enter $J$ at $y=b+1+q$. The jump is coprime. If $J$ is Hamiltonian, open its cycle at $y$. This includes odd $s$ since then $b$ and $d$ are odd. In the remaining even case $Q_s\mid c$ by Theorem~\ref{thm:interval-hamiltonicity}. The offset $Y=c-y=r+s-q$ is odd with $s-1\ge Y\ge r/2-1\ge6$. Apply Lemma~\ref{lem:normalized-mixed-path} with $z=c$ and the map $i\mapsto c-i$.
\end{proof}

\begin{theorem}[Universal branch graft]\label{thm:universal-branch-graft}
For every integer $b$ and arbitrary positive arm lengths $r,s$, a path of order $r+s+1$ whose specified internal branch separates arms of lengths $r,s$ admits a coprime labeling on $[b+1,b+r+s+1]$ with its branch coprime to $b$.
\end{theorem}
\begin{proof}
Order the arms so that $r\le s$. For even $b$, Lemma~\ref{lem:odd-branch-interface} puts the branch at $b+1$. For odd $b$ use Lemma~\ref{lem:dyadic-prime-reversal} when $r$ is odd and Lemma~\ref{lem:even-arm-reversal} when $r$ is even.
\end{proof}

\subsection{Unicyclic and tree consequences}

\begin{theorem}[Positive-stem forks with a Hamiltonian end-cycle block]\label{thm:all-positive-stem-endcycle}
For arbitrary $m\ge3$, $\ell,r,s\ge1$, every interval of order $N=m+\ell+r+s$ having at least one Hamiltonian end subinterval of length $m$ admits a coprime labeling of $F_{m,\ell;r,s}$.
\end{theorem}
\begin{proof}
By signed reflection orient the interval with the Hamiltonian cycle block first, and assign its final label to the cycle root. Use the next $\ell-1$ labels consecutively on the initial stem. The remaining block is the two arms with their branch, with precisely $r+s+1$ labels. Theorem~\ref{thm:universal-branch-graft} supplies its labeling and its edge to the preceding vertex. No parity or size condition on the arms is needed.
\end{proof}

\begin{theorem}[Complete classification of odd-cycle odd-stem forks]\label{thm:odd-stem-complete}

For every odd $m\ge3$, odd $\ell\ge1$, and arbitrary positive arm lengths $r,s$,
\[
 \boxed{\ F_{m,\ell;r,s}\text{ is uniformly prime}
 \quad\Longleftrightarrow\quad r\equiv s\pmod2.\ }
\]
\end{theorem}
\begin{proof}
Necessity follows from Proposition~\ref{prop:two-leaf-alpha}. Equal arm parities give even order, so signed reflection allows an odd start. The first $m$ labels then form a Hamiltonian block and Theorem~\ref{thm:all-positive-stem-endcycle} applies.

\end{proof}

\begin{figure}[htbp]
\centering
\begin{tikzpicture}[scale=.9,n/.style={circle,draw,fill=white,inner sep=1pt,minimum size=5.5mm,font=\small},rev/.style={n,fill=blue!12}]
\foreach \i/\ang in {7/0,1/51.43,2/102.86,3/154.29,4/205.71,5/257.14,6/308.57}{\node[n] (c\i) at (\ang:1.05) {\i};}
\draw (c1)--(c2)--(c3)--(c4)--(c5)--(c6)--(c7)--(c1);
\node[n] (a) at (1.8,0) {8};\node[n] (b) at (2.55,0) {9};\node[rev] (x) at (3.35,0) {11};
\draw (c7)--(a)--(b);\draw[blue!70!black,thick] (b)--(x);
\foreach \lab/\xx in {12/4.1,13/4.82,26/6.2,27/6.92,10/7.64}{\node[rev] (t\lab) at (\xx,.85) {\lab};}
\draw (x)--(t12)--(t13);\draw (t13)--(5.1,.85);\node at (5.5,.85) {$\cdots$};\draw (5.9,.85)--(t26)--(t27);\draw[blue!70!black,thick] (t27)--(t10);
\foreach \lab/\xx in {28/4.1,29/4.82,45/6.2,46/6.92}{\node[n] (l\lab) at (\xx,-.85) {\lab};}
\draw[blue!70!black,thick] (x)--(l28);\draw (l28)--(l29)--(5.1,-.85);\node at (5.5,-.85) {$\cdots$};\draw (5.9,-.85)--(l45)--(l46);
\node[font=\small] at (5.85,1.42) {$r=17$};\node[font=\small] at (5.85,-1.42) {$s=19$};
\end{tikzpicture}
\caption[An unrestricted odd-stem fork]{A coprime labeling of $F_{7,3;17,19}$ on $[1,46]$. Reverse the labels $11,\ldots,27$ in the path between the two leaves. The nonconsecutive path differences are $17$, and the stem joins $9$ to the branch label $11$ by difference two. The ellipses stand for consecutive labels.}
\label{fig:prime-reversal-fork}
\end{figure}
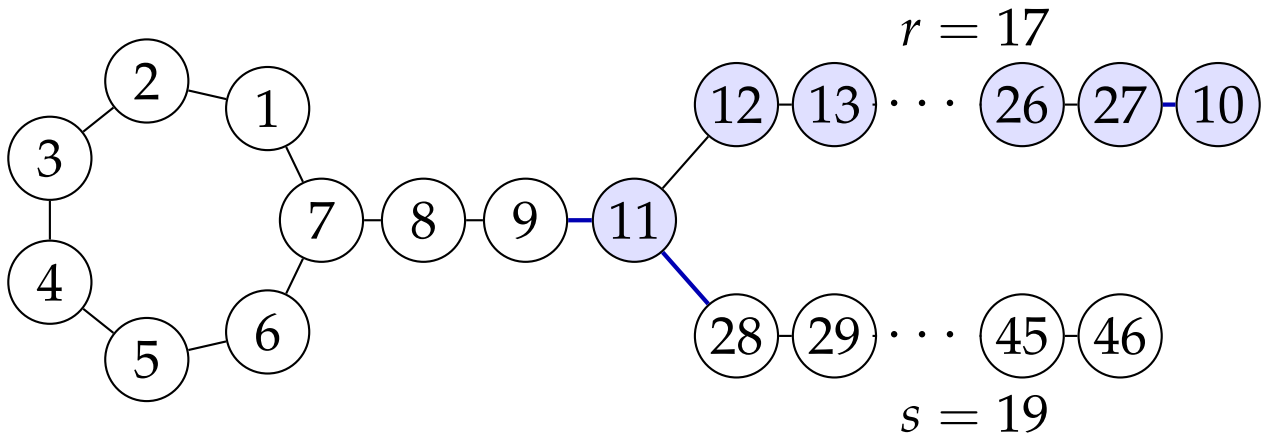

\begin{corollary}[Odd cycles with positive even stems and mixed arms]\label{cor:odd-even-stem-mixed}
Let $m\ge3$ be odd and let $\ell\ge2$ be even. If the arms have opposite parities, then $F_{m,\ell;r,s}$ is uniformly prime for all positive lengths $r,s$. If both arms are even the graph is not UPG. If both arms are odd, all odd-start intervals admit coprime labelings.
\end{corollary}
\begin{proof}
For opposite parities the full order is even, so signed reflection gives an odd-start interval and its first $m$ labels form a Hamiltonian block. Theorem~\ref{thm:all-positive-stem-endcycle} applies. The both-even obstruction is Proposition~\ref{prop:two-leaf-alpha}. For both odd arms the same positive-stem construction works on every odd-start interval.
\end{proof}

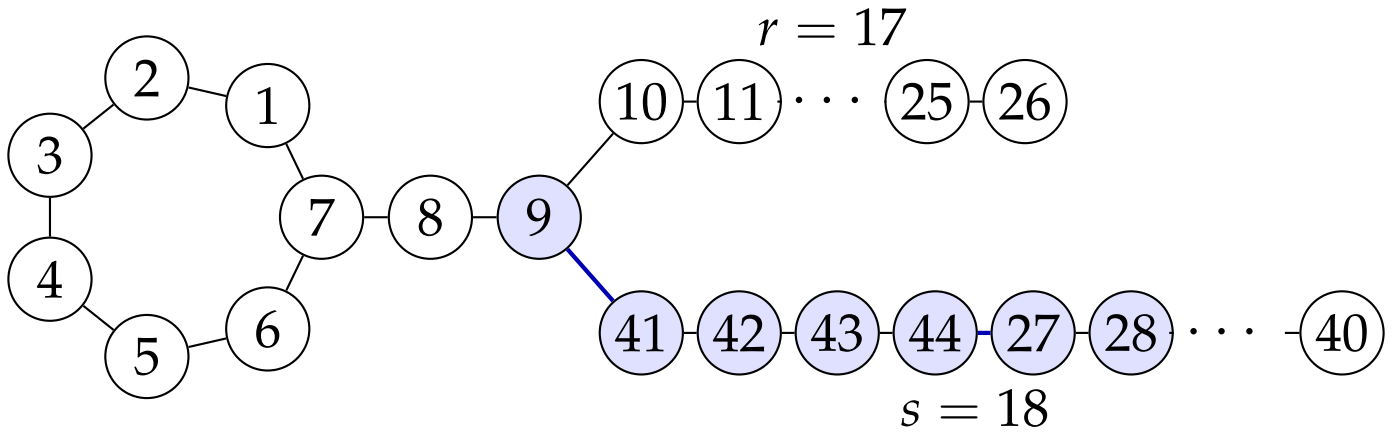
\begin{figure}[htbp]
\centering
\begin{tikzpicture}[scale=.9,n/.style={circle,draw,fill=white,inner sep=1pt,minimum size=5.5mm,font=\small},rev/.style={n,fill=blue!12}]
\foreach \i/\ang in {7/0,1/51.43,2/102.86,3/154.29,4/205.71,5/257.14,6/308.57}{\node[n] (c\i) at (\ang:1.05) {\i};}
\draw (c1)--(c2)--(c3)--(c4)--(c5)--(c6)--(c7)--(c1);
\node[n] (a) at (1.85,0) {8};\node[rev] (x) at (2.65,0) {9};\draw (c7)--(a)--(x);
\foreach \lab/\xx in {10/3.4,11/4.12,25/5.5,26/6.22}{\node[n] (t\lab) at (\xx,.85) {\lab};}
\draw (x)--(t10)--(t11);\draw (t11)--(4.4,.85);\node at (4.8,.85) {$\cdots$};\draw (5.2,.85)--(t25)--(t26);
\foreach \lab/\xx in {41/3.4,42/4.12,43/4.84,44/5.56,27/6.28,28/7.0}{\node[rev] (l\lab) at (\xx,-.85) {\lab};}
\draw[blue!70!black,thick] (x)--(l41);\draw (l41)--(l42)--(l43)--(l44);\draw[blue!70!black,thick] (l44)--(l27);\draw (l27)--(l28);
\node[n] (l40) at (8.55,-.85) {40};\draw (l28)--(7.28,-.85);\node at (7.7,-.85) {$\cdots$};\draw (8.13,-.85)--(l40);
\node[font=\small] at (4.8,1.4) {$r=17$};\node[font=\small] at (5.85,-1.4) {$s=18$};
\end{tikzpicture}
\caption[Mixed-parity fork on an odd cycle with an even stem]{A labeling of $F_{7,2;17,18}$ on $[1,44]$. The even preceding label $8$ joins the branch $9$ consecutively, while the long arm starts at $41$ by a dyadic jump of difference $32$. The consecutive cycle block $[27,44]$ is opened at $41$ to form the long arm.}
\label{fig:universal-mixed-fork}
\end{figure}

For even $m$, Corollary~\ref{cor:tadpole-exception-density} and Theorem~\ref{thm:all-positive-stem-endcycle} give the independence classification without arm restrictions whenever $t=\ell+r+s$ avoids $0,\pm(m-1)$ modulo $Q_m$ ($m\ge6$), or $3\nmid t$ when $m=4$. The simultaneous bad-end intervals and the even-start intervals with two odd arms on an odd cycle with even stem require other constructions; for the latter see Theorems~\ref{thm:arm-cycle-stem}, \ref{thm:sublinear-odd-stem} and~\ref{thm:linear-odd-cycle-stem}.

\subsection{Consequences for trees and other rooted graphs}
The branch-graft theorem is independent of cycles. If a rooted graph admits coprime labelings on each interval of its order with the root at its largest label, attaching one new branch vertex to that root and two arbitrary positive-length arms gives a uniformly prime graph. Indeed, partition the interval into the old graph and the branch-and-arms block, and apply Theorem~\ref{thm:universal-branch-graft} to the latter.

\begin{corollary}[Every three-leaf tree]\label{cor:tripod-upg}
Every tree with exactly three leaves is uniformly prime. Moreover, for every specified leaf and every signed interval of the order of the tree, the leaf can be assigned either extreme label in separate labelings.
\end{corollary}
\begin{proof}
The degree-sum identity for a tree with three leaves gives exactly one vertex of degree three and no vertex of larger degree. It is therefore a spider with three positive leg lengths. Label the specified leaf and the other vertices of its leg, excluding the branch, consecutively from the smallest label towards the branch; call the last label $b$. The universal graft theorem labels its two other arms and branch on the remaining interval, regardless of their parities. This fixes the specified leaf at the smallest label. Signed reflection gives a labeling with it at the largest label.
\end{proof}

Ordinary prime labelings of spiders are known (see Gallian~\cite{uni:Gallian}); the assertion here is over every translated interval. In particular, together with paths and the one-vertex tree, this proves uniform primality for all trees with at most three leaves, without a diameter condition.

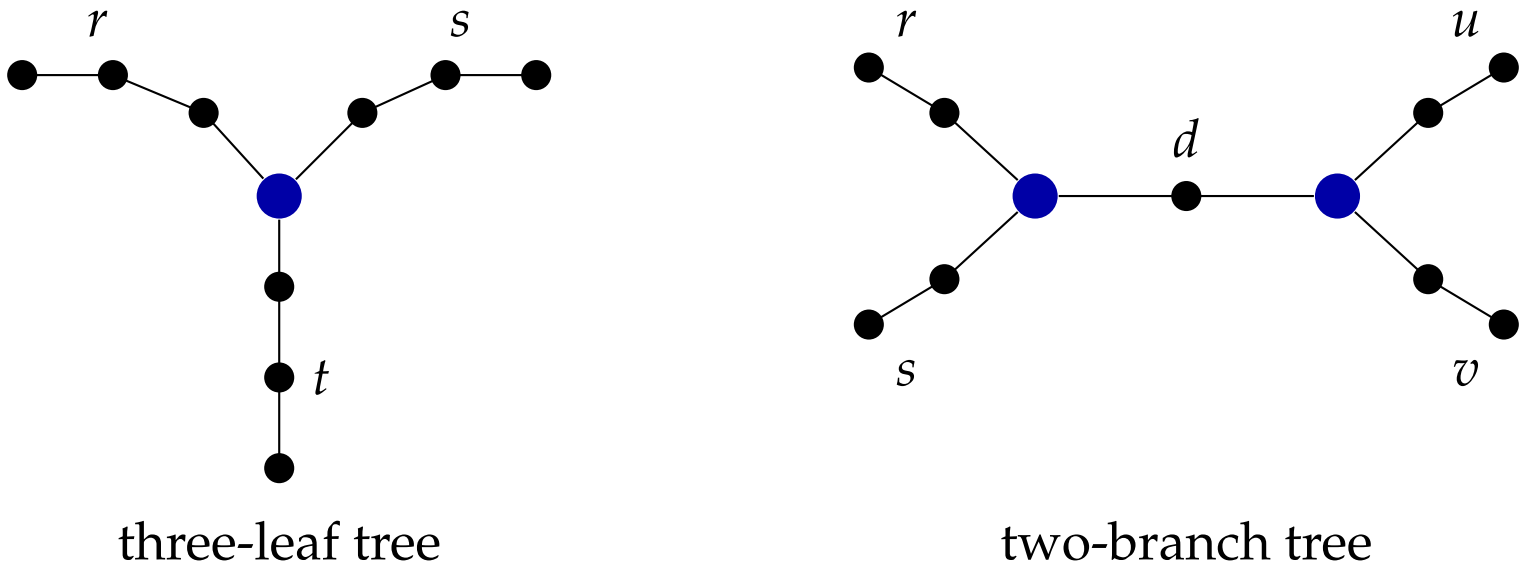
\begin{figure}[htbp]
\centering
\begin{tikzpicture}[font=\small,v/.style={circle,fill=black,inner sep=2pt},root/.style={circle,fill=blue!65!black,inner sep=3pt}]
\node[root] (a) at (0,0) {};\draw (a)--(-.5,.55)--(-1.1,.8)--(-1.7,.8);\draw (a)--(.55,.55)--(1.1,.8)--(1.7,.8);\draw (a)--(0,-.6)--(0,-1.2)--(0,-1.8);
\foreach \p in {(-.5,.55),(-1.1,.8),(-1.7,.8),(.55,.55),(1.1,.8),(1.7,.8),(0,-.6),(0,-1.2),(0,-1.8)}{\node[v] at \p {};}
\node at (-1.2,1.14) {$r$};\node at (1.2,1.14) {$s$};\node[right] at (.08,-1.2) {$t$};\node at (0,-2.28) {three-leaf tree};
\begin{scope}[xshift=6cm]
\node[root] (b) at (-1,0) {};\node[root] (c) at (1,0) {};\node[v] at (0,0) {};\draw (b)--(c);
\draw (b)--(-1.6,.55)--(-2.1,.85) (b)--(-1.6,-.55)--(-2.1,-.85);
\draw (c)--(1.6,.55)--(2.1,.85) (c)--(1.6,-.55)--(2.1,-.85);
\foreach \p in {(-1.6,.55),(-2.1,.85),(-1.6,-.55),(-2.1,-.85),(1.6,.55),(2.1,.85),(1.6,-.55),(2.1,-.85)}{\node[v] at \p {};}
\node at (-1.85,1.14) {$r$};\node at (-1.85,-1.17) {$s$};\node at (1.85,1.14) {$u$};\node at (1.85,-1.17) {$v$};\node[above] at (0,.12) {$d$};\node at (0,-2.28) {two-branch tree};
\end{scope}
\end{tikzpicture}
\caption[Three-leaf and two-branch trees]{The specified-leaf construction of Corollary~\ref{cor:tripod-upg} and the two-branch tree of Theorem~\ref{thm:two-branch-complete}. All indicated lengths are arbitrary positive integers.}
\label{fig:unrestricted-graft-trees}
\end{figure}

The rooted flexibility in Corollary~\ref{cor:tripod-upg} will further improve the large-cycle result in Section~\ref{nav:sec:long-stems}.

\section{Rooted tripods and trees with at most four leaves}\label{nav:sec:rooted-tripods}\label{subsec:strict-tripod}
In a tree whose edges all join opposite label parities, the even labels are exactly one of the two bipartition classes. For a three-leaf tree having two odd legs and one even leg, the classes have sizes differing by one. We establish a stronger form of uniform primality on the intervals whose larger class consists of even labels. This will permit an odd cycle to be inserted at the terminal of the even leg.

\begin{definition}[Parity-respecting coprime labeling]\label{def:strict-parity}
A coprime labeling is parity-respecting (or strict-parity) if the labels at the ends of every edge have opposite parity. For a connected bipartite graph this identifies the bipartition classes with the odd- and even-labeled vertices. Odd--odd edges are allowed in ordinary coprime labelings but not in parity-respecting ones.
\end{definition}

\subsection{Alternating paths for the strict parity condition}
The odd-extreme construction need not alternate. When the shorter arm is even and the longer one odd, we use a reversal or enter the longer arm at an even label away from its endpoints.
\begin{lemma}[Central starts on odd intervals with even endpoints]\label{lem:central-odd-even}
Let $J=[d,c]$ have even endpoints and let $y\in J$ be even. Suppose $k\ge8$ is even, $Q_k>c-d$, and
\[
 \min(y-d,c-y)\ge2k-4.
\]
There is a coprime Hamiltonian path of $J$ starting at $y$.
\end{lemma}
\begin{proof}
There is at most one multiple $z$ of $Q_k$ in $J$. For a prime $3\le p<k$ not dividing $y-1$, put $w=y+p-2$. If neither $w$ nor $c$ is a multiple of $Q_k$, the even interval $[w,c]$ has length $c-y-p+3\ge k$. It has a special Hamiltonian cycle containing $\{w,w+1\}$ by the even-interval theorem following Theorem~\ref{thm:interval-hamiltonicity}. Open it at that edge to obtain a path from $w$ to $w+1$, then use the order
\[
 y,y+1,\ldots,w-1,\quad w,\ldots,w+1,\quad y-1,y-2,\ldots,d.
\]
The jump to $y-1$ has difference $p$ and is coprime. Signed reflection gives the analogous construction toward the left with $p\nmid y+1$.

If $z$ is absent, or $z\le y$ and $z\ne y-1$, use the rightward construction, since $y-1$ is not a multiple of $Q_k$ and neither $w$ nor $c$ is exceptional. If $z\ge y+1$ and $z\ne y+1$, use its reflected version. If $z=y-1$, use the reflected version with $p=5$; if $z=y+1$, use the rightward version with $p=5$. The connector on the opposite side differs by two from $z$, so is not divisible by five, and the new block starts three units from $y$, not at $z$. All block lengths are at least $k$ by the assumed margins. This gives the asserted path.
\end{proof}

\begin{lemma}[Even shorter arm, even boundary]\label{lem:even-shorter-mixed}
Let $b$ be even, $r$ even and $s$ odd, with $1\le r<s$. The two arms with their branch have a coprime labeling on $[b+1,b+r+s+1]$ whose branch label is coprime to $b$. Moreover, every edge of the arm path and its boundary edge can be made to join opposite label parities.
\end{lemma}
\begin{proof}
If $j=r+1$ is a prime power, the consecutive labeling or the prefix reversal of length $j$ from Lemma~\ref{lem:even-arm-reversal} works, with alternating parities. This covers even $r\le12$. Otherwise $r\ge14$. Put $j=r+1$, $n=r+s+1$, $u=r/2+1$, $d=b+r+2$, $c=b+r+s+1$. Choose an odd prime
\[
 r+1<q\le\min(r+s,s+r/2+1).
\]
If $q\mid b+1$, the prime reversal of Lemma~\ref{lem:prime-reversal} with $p=q$ and starting position $u$ works: the two boundary residues reduce to $u-2,u-1$, both nonzero, and $q\nmid b$. The reversal fits because $q>r+1$ and $u+q-1\le n$. Otherwise put $b+1$ at the branch, use the next $r$ labels for the short arm, and attach the long arm at $y=b+1+q$ in $[d,c]$. This is a coprime prime jump. The interval has even endpoints, $y$ is even, and its endpoint margins are $q-r-1$ and $r+s-q$.

For $s\ge69$ choose $r+s/4<q\le r+s/2$ by Nagura, since $r\le s$ and $r+s/4>25$. Take $k=8$ if $s\le105$, $k=12$ if $107\le s<193$, and $k=2\lfloor s/32\rfloor$ if $s\ge193$. The inequalities $Q_k>s-1$ follow from $Q_8=105$, $Q_{12}=1155$ and, in the last range, $s<16k+32<2k^2<Q_k$ by~\eqref{eq:tadpole-primorial}; the two margins are at least $2k$ (the smaller exceeds $s/4-1$). Lemma~\ref{lem:central-odd-even} supplies the required long-arm path.

For the finite length range $15\le s\le67$ odd and $14\le r<s$ even, there are $378$ pairs. In $359$ of them a prime satisfies
\[
 r+13\le q\le\min(r+s-12,s+r/2+1).
\]
Here both margins are at least $12$ and $Q_8=105>s-1$, so the same lemma with $k=8$ applies. The remaining nineteen pairs are
\[
 \begin{gathered}
 (14,15),(14,17),(16,17),(14,19),(16,19),(18,19),\\
 (14,21),(16,21),(18,21),(20,21),(14,23),(16,23),\\
 (18,23),(20,23),(22,23),(14,25),(20,25),(22,25),(20,27).
\end{gathered}
\]
For each of these, check the $1155$ possible even starts $b=2a$ with $0\le a<1155$. Test primes $r+1<q\le\min(r+s-1,s+r/2+1)$, directions $\sigma=\pm1$, and $p\in\{3,5,7\}$. In the signed interval $[D,C]$ with starting label $Y$ (equal to $[d,c],y$ if $\sigma=1$, or $[-c,-d],-y$ otherwise), require
\[
 L=C-Y-p+3\in\{2,4,6,8,10,12\},\qquad
 p\nmid Y-1,
\]
and, for $L\ge4$, require $Q_L\nmid Y+p-2$ and $Q_L\nmid C$. These conditions guarantee the opened-block path of Lemma~\ref{lem:central-odd-even}, with a consecutive edge in the length-two case. The conditions depend only on $b$ modulo $2\cdot1155$, since all odd primes involved are at most eleven. The exact certificate described in Appendix Section~\ref{app:two-leaf-certificates} finds a choice for all $19\cdot1155=21945$ cases. The choice of $q$ is thus valid for every even $b$; if $q\mid b+1$ use the reversal instead, which does not require that additional residue to be included in the certificate. All reversals have odd length and preserve the original alternating parities. The directed-path construction also alternates, and the odd-prime boundary jump joins opposite parities. This proves the strengthened assertion for every length.
\end{proof}

\begin{theorem}[Strict parity for two odd legs and one even leg]\label{thm:strict-parity-tripod}
Let $T$ be a three-leaf tree with leg lengths $r,s,L$, where $r,s$ are odd and $L$ is even. On every even-start interval of its order it has a coprime labeling in which every edge joins an even and an odd label. Its branch and the leaf on the even leg receive odd labels, and both other leaves receive even labels.
\end{theorem}
\begin{proof}
If $L<\max(r,s)$, choose one odd leg as a preceding path so that the other odd leg exceeds $L$. Its labels are consecutive from the even start to an even boundary. The strengthened alternating version of Lemma~\ref{lem:even-shorter-mixed} labels the remaining path with its branch and its even and odd arms, including the boundary edge. Hence all edges of the tree alternate.

Assume $L>r,s$. (Equality is impossible by parity.) If $L+1$ is a prime power, label the $r$-leg consecutively from its leaf, stopping just before the branch. Order the remaining path from the $L$-leg leaf, with the branch at position $L+1$. The consecutive labeling or the prefix reversal of Lemma~\ref{lem:even-arm-reversal} works regardless of the other arm length, since the reversal uses just the first $L+1$ positions. Its odd length preserves every parity. This includes $L=2,4,6$. Suppose $L\ge8$. Write $a$ for the even start, $C=a+r+s+L$ for the even end, and $N_0=r+s+L+1$ for the order. Label the shorter odd leg $r$ consecutively from $a$, give the branch $x=a+r$, and the other odd leg its consecutive labels $x+1,\ldots,x+s$. The remaining even-length interval is
\[
 J=[d,C]=[a+r+s+1,C].
\]
It starts odd and ends even. To label the even leg alternately, it suffices to join $x$ to an even start of a parity-alternating Hamiltonian path of $J$. There is also the signed reflected placement with the same lengths and inequalities. In either placement an odd jump in $[s+1,s+L]$ leads from the branch into $J$.

Since $N_0-1<3L<Q_L$ for even $L\ge8$ (use $Q_8=Q_{10}=105$ and~\eqref{eq:tadpole-primorial}), at most one label $z$ is divisible by $Q_L$.

\emph{At least one end block is Hamiltonian.}
Orient with $J$ Hamiltonian. Any odd prime $q\in[s+1,s+L]$ avoiding $x$ permits entry at $x+q$. Opening the cycle there gives an alternating path since a coprime cycle of even order on consecutive labels must alternate.

If $s\ge L/2$, choose a prime $s<q\le s+L/2+1$. For $s\ge25$ apply Nagura at $s$, and for $s=5,7,\ldots,23$ take $7,11,11,13,17,17,19,23,23,29$, respectively. Then $q>L/2+1$. If $q\mid x$, put $b=x-1$ and order the remaining path from the even-leg leaf. Its branch is at $j=L+1$. In Lemma~\ref{lem:prime-reversal} take $p=q$ and $u=L/2+1$. We have $j\le u+q-1\le L+s+1$, and the boundary residues $u-2,u-1$ are positive and below $q$. Also $q\nmid b$. The odd-length reversal preserves alternation, including the edge from $b$.

Suppose $s<L/2$. Choose a prime $3L/4<q<L$ except that for $L=10$ take $7$. For $L\ge34$ apply Nagura at $\lfloor3L/4\rfloor$. For $L=8,12,14,\ldots,32$ use respectively
\[
 7,11,13,13,17,19,19,23,23,23,29,31.
\]
Thus $q>L/2+1$ and $L+s-r<2q$, also for $L=10$ since then $s\le3$. If both blocks are Hamiltonian, the two physical branch candidates $a+r,C-r$ differ by the positive even number $L+s-r$. This cannot be a multiple of the odd prime $q$ below $2q$, so one orientation works. If only $J$ is Hamiltonian, the other block has an endpoint $z=a$ or $a+L-1$ divisible by $Q_L$, hence by $q$. Now $|x-z|$ is either $r<q$ or the positive even number $L-r-1<2q$. Neither is divisible by $q$, so again $q\nmid x$.

\emph{Neither end block is Hamiltonian.}
The unique exceptional label must be the common inner endpoint $d=a+L-1$, forcing $L=r+s+2$. Use the longer odd leg $s$ as the preceding path, so the branch is now $x'=a+s=d-(r+1)$. Give the shorter odd leg the next $r$ labels. With the same choice of $q>L/2+1$ below $L$, we have $q\mid d$ and $0<r+1\le L/2$, so $q\nmid x'$. Enter $J$ at $x'+q=d+Y$, where $Y=q-(r+1)$ is odd and $3\le Y<L$. Lemma~\ref{lem:normalized-mixed-path} gives an alternating traversal ending at $d$. All edges alternate, and the leaf parities follow from the leg lengths.

\end{proof}

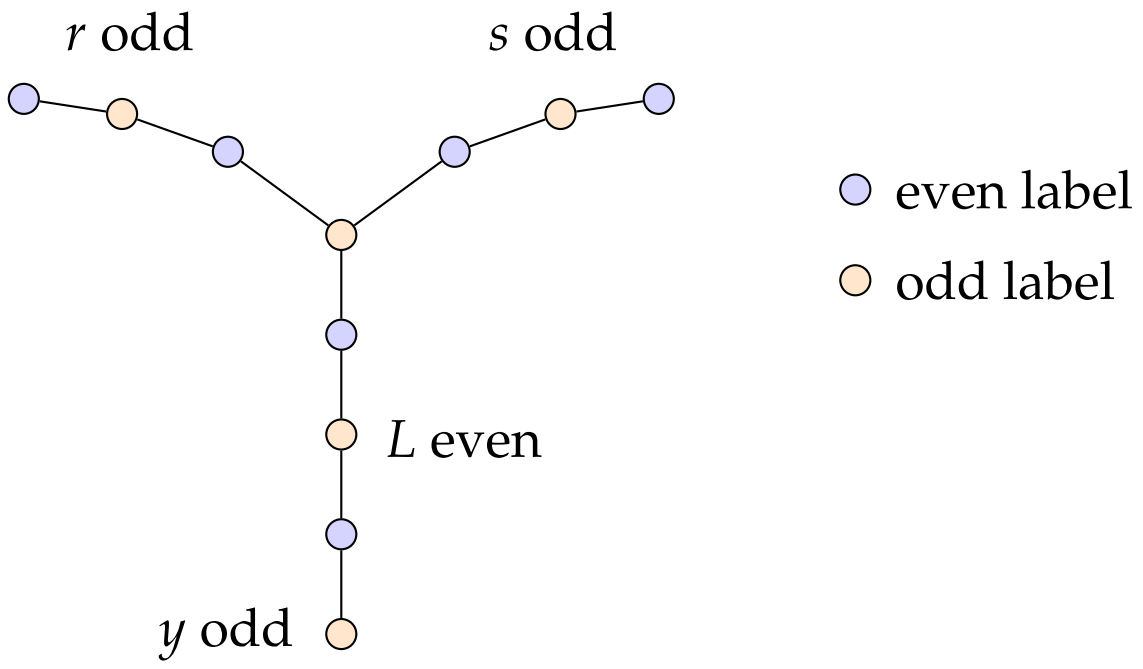
\begin{figure}[htbp]
\centering
\begin{tikzpicture}[font=\small,dot/.style={circle,draw=black,inner sep=2pt},even/.style={dot,fill=blue!17},odd/.style={dot,fill=orange!20}]
\node[odd] (a) at (0,0) {};\node[even] (r1) at (-.75,.55) {};\node[odd] (r2) at (-1.45,.8) {};\node[even] (r3) at (-2.1,.9) {};
\node[even] (s1) at (.75,.55) {};\node[odd] (s2) at (1.45,.8) {};\node[even] (s3) at (2.1,.9) {};
\node[even] (t1) at (0,-.66) {};\node[odd] (t2) at (0,-1.32) {};\node[even] (t3) at (0,-1.98) {};\node[odd] (t4) at (0,-2.64) {};
\draw (a)--(r1)--(r2)--(r3) (a)--(s1)--(s2)--(s3) (a)--(t1)--(t2)--(t3)--(t4);
\node[above] at (-1.4,1.08) {$r$ odd};\node[above] at (1.4,1.08) {$s$ odd};\node[right] at (.15,-1.35) {$L$ even};\node[left] at (-.18,-2.64) {$y$ odd};
\node[even] at (3.4,.3) {};\node[right] at (3.53,.3) {even label};
\node[odd] at (3.4,-.3) {};\node[right] at (3.53,-.3) {odd label};
\end{tikzpicture}
\caption[An odd-accessible terminal of a parity-respecting tripod]{Schematic odd and even leg lengths. On every even-start interval, Theorem~\ref{thm:strict-parity-tripod} realizes the indicated bipartition by a coprime labeling; the terminal $y$ of the even leg is odd.}
\label{fig:strict-parity-tripod}
\end{figure}

\subsection{Shared tripod templates and a larger finite-core classification}
An entire collection of cycle--stem cores can share the same offset permutations. Fix $D\ge3$ and two positive arm lengths $u,v$. Let $T_{D;u,v}$ be the tree with a path $p_0,\ldots,p_{D-1}$ of $D$ vertices and two further paths of lengths $u,v$ attached at $p_{D-1}$. For $3\le m\le D$, add the edge $p_0p_{m-1}$. The resulting graph is precisely $F_{m,D-m;u,v}$: the stem is the remaining subpath from $p_{m-1}$ to $p_{D-1}$. Thus changing $m$ changes only one edge. The case $m=D$ is the common-root form. This observation permits simultaneous finite verification over all cycle lengths rather than independent searches for each graph.

\begin{lemma}[Shared cycle-closure certificate]\label{lem:shared-cycle-certificate}
Let $\mathcal P$ be a finite set of primes containing two, $P=\prod_{p\in\mathcal P}p$, and $n=D+u+v$. Fix a set of prescribed terminal offsets, and let $A$ consist of the desired starting residues modulo $P$ (all residues, or one parity). Suppose a collection of offset permutations of $0,\ldots,n-1$ on $T_{D;u,v}$ satisfies the prescribed terminal offsets and every tree-edge difference is supported on $\mathcal P$. For a permutation $f$ and each desired $3\le m\le D$, use its closing edge only if $|f(p_0)-f(p_{m-1})|$ is also supported on $\mathcal P$.

If, for every desired $m$ and residue in $A$, at least one permutation has coprime edges on the tree and the corresponding closing edge, then every $F_{m,D-m;u,v}$ has the prescribed terminal labeling on every interval of the desired starting residues.
\end{lemma}
\begin{proof}
For an edge with offsets $i,j$, the gcd of the two translated labels is
$\gcd(a+i,j-i)$. If its difference is supported on $\mathcal P$, the coprimality condition is exactly the exclusion of $a\equiv-i\pmod p$ for each $p\in\mathcal P$ dividing $j-i$. Hence it is periodic modulo $P$, regardless of the magnitude or sign of $a$. Each chosen offset permutation is bijective. The stated cover gives a valid labeling of the tree and the specified added edge on every required interval. By construction that graph has the indicated cycle and stem and the two prescribed arms.
\end{proof}

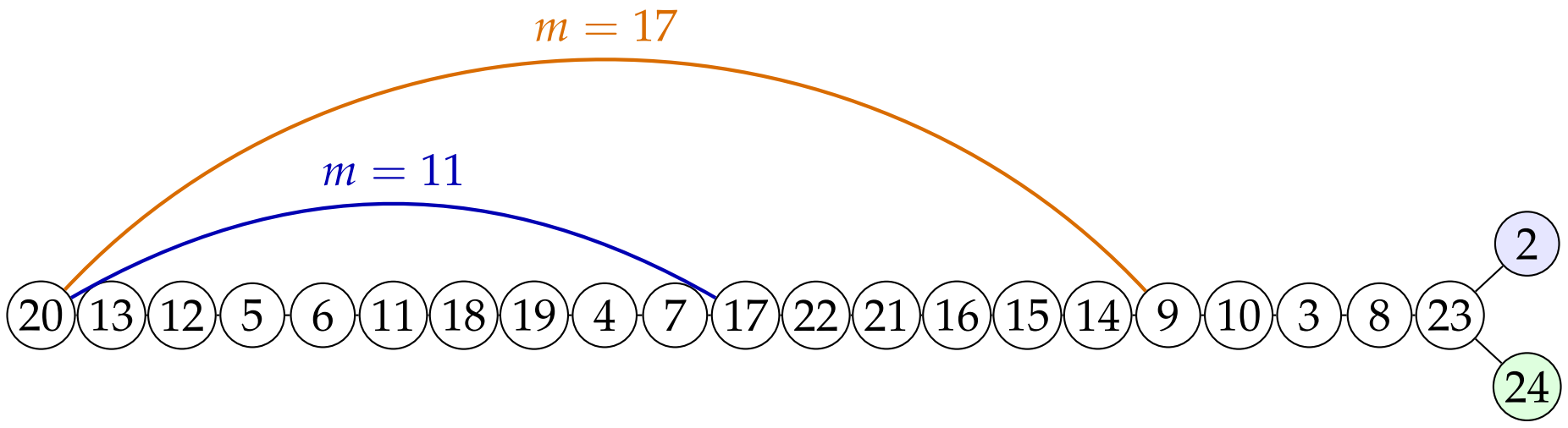
\begin{figure}[htbp]
\centering
\begin{tikzpicture}[font=\small,n/.style={circle,draw,fill=white,inner sep=1pt,minimum size=5mm},scale=.86]
\foreach \i/\lab in {0/20,1/13,2/12,3/5,4/6,5/11,6/18,7/19,8/4,9/7,10/17,11/22,12/21,13/16,14/15,15/14,16/9,17/10,18/3,19/8,20/23}{
 \node[n] (p\i) at ({.64*\i},0) {\lab};
}
\foreach \i in {0,...,19}{\pgfmathtruncatemacro{\j}{\i+1}\draw (p\i)--(p\j);}
\node[n,fill=blue!10] (L) at (13.5,.65) {2};
\node[n,fill=green!13] (R) at (13.5,-.65) {24};
\draw (p20)--(L) (p20)--(R);
\draw[blue!70!black,thick,bend left=30] (p0) to node[above] {$m=11$} (p10);
\draw[orange!85!black,thick,bend left=47] (p0) to node[above] {$m=17$} (p16);
\end{tikzpicture}
\caption[One tripod labeling with several cycle closures]{An offset template for $D=21$, $u=v=1$, translated to $[2,24]$. The path and its two leaves have coprime edges. Adding either the blue edge $20$--$17$ or the orange edge $20$--$9$ gives respectively $F_{11,10;1,1}$ or $F_{17,4;1,1}$, with upper terminal $24$. The chords are alternatives, not simultaneous edges of a unicyclic graph.}
\label{fig:shared-cycle-closures}
\end{figure}

\begin{theorem}[All fork and common-root cores through cycle--stem size 99]\label{thm:shared-fork-99}
Let $m\ge3$, $\ell\ge0$, $r,s\ge1$, and put $D=m+\ell$. If $D\le99$, then
\[
 F_{m,\ell;r,s}\text{ is uniformly prime}
 \quad\Longleftrightarrow\quad
 \alpha(F_{m,\ell;r,s})\ge\left\lceil\frac{m+\ell+r+s}{2}\right\rceil.
\]
There is no bound on $r$ or $s$.
\end{theorem}
\begin{proof}
Necessity follows from Theorem~\ref{uni:thm:alpha}. For $D\le15$, the earlier parity-terminal classification and the odd-stem theorem apply. It remains to establish sufficiency for $16\le D\le99$.

For each $D$ in the indicated range use the prime support
\[
 \mathcal P_D=\{2,3,5,7\}\cup\{p:p\text{ prime},\ p\mid D\}.
\]
The periods $P_D=\prod_{p\in\mathcal P_D}p$ are at most $20370$ in this range. The shared certificates described in Appendix Section~\ref{app:two-leaf-certificates} give the following rows. A cycle length in a row lies between three and $D$ inclusive, with the parity specified. In rows for odd cycles, $D$ is odd and not a prime power.
\begin{center}\small
\begin{tabular}{llll}
\toprule
Cycle lengths & Core arms $(u,v)$ & Start & Terminal offsets\\
\midrule
even & $(1,1)$ & all & upper\\
even, $D$ odd & $(2,2)$ & all & both\\
even, $D$ even & $(2,2)$ & even & both\\
odd & $(1,1)$ & even & upper\\
odd & $(2,2)$ & odd & both\\
odd, $m=D$ & $(1,2)$ & even & both\\
\bottomrule
\end{tabular}
\end{center}
Here an odd-cycle row includes zero stem when $m=D$. There are $225$ shared profiles, each a common list of permutations on a tripod for all cycle lengths in the specified row. The verifier checks the exact requirements in Lemma~\ref{lem:shared-cycle-certificate}, and covers $23\,277\,240$ cycle/profile/residue triples using $408\,573$ shared permutations. These are full periodic covers, not checks of a bounded set of actual starting integers.

First let $m$ be even. If the shorter arm has length one, the $(1,1)$ row extends the other arm consecutively at the upper terminal by Lemma~\ref{lem:two-leaf-terminal}. If both arms have length at least two, begin with $(2,2)$ and use both terminal ends. When $D$ is even, the $(2,2)$ core has even order; an odd-start interval can be negated and reversed to give an even-start interval, and the interchangeable arms can be swapped to restore the two designated terminal positions. Thus the $(2,2)$ rows supply both starting parities in all cases. Extend the two arms independently.

Now let $m$ be odd. An odd stem is already classified by Theorem~\ref{thm:odd-stem-complete}, and odd prime-power $D$ is classified by Theorem~\ref{thm:prime-power-fork}. Consider even $\ell$ and non-prime-power $D$. Two even arms are excluded by Proposition~\ref{prop:two-leaf-alpha}. Mixed arms for positive stem are covered by Corollary~\ref{cor:odd-even-stem-mixed}. For a common root with mixed arms, order them as $r$ odd and $s$ even. The total order is even, so orient by signed reflection to start even. Remove $r-1$ and $s-2$ labels from its opposite ends, respectively. Both removals are even and the core $(1,2)$ starts even, so its labeling extends by Lemma~\ref{lem:two-leaf-terminal}.

For two odd arms, odd starts are covered by Lemma~\ref{lem:odd-start-common}. In an even-start interval, when one arm has length one, use the $(1,1)$ row and lengthen the other arm by the even number of extra labels. Otherwise remove $r-2$ labels below and $s-2$ above; these numbers are odd, so the core $(2,2)$ starts odd. The two-terminal parity-restricted labeling extends to the original interval. This proves every admissible parity, including a common root.
\end{proof}

The restricted-support shared certificates establish new cycle--stem cores without exhaustive searches at the much larger full primorial periods of their orders. For example, one labeling in Figure~\ref{fig:shared-cycle-closures} simultaneously certifies multiple cycle--stem decompositions. The finite upper bound on $D$ does not impose any bound on the order of graphs covered by the theorem, because the lengths of the arms are arbitrary.

\subsection{Four leaves and the odd extreme of an arm path}
\begin{definition}[Four-leaf tree types]\label{def:four-leaf-types}
Write $B_{d;r,s;u,v}$ for the tree with two degree-three vertices at distance $d\ge1$, with exterior arms of positive lengths $r,s$ and $u,v$ at the two respective branches. Write $S(\ell_1,\ell_2,\ell_3,\ell_4)$ for the spider with four positive leg lengths. These exhaust the trees having exactly four leaves: for a tree with at least two vertices, $\sum_{\deg w\ge3}(\deg w-2)$ equals the number of leaves minus two.
\end{definition}

\begin{theorem}[Every two-branch tree is uniformly prime]\label{thm:two-branch-complete}
For all positive integers $d,r,s,u,v$, the tree $B_{d;r,s;u,v}$ is uniformly prime.
\end{theorem}
\begin{proof}
For $d\ge2$, label the $d-1$ internal connector vertices consecutively on the middle interval, leaving blocks of lengths $r+s+1$ and $u+v+1$ at the two ends. Apply Theorem~\ref{thm:universal-branch-graft} outward at the two extremes of the connector (using signed reflection on the left). For $d=2$ one vertex supplies both preceding labels.

For \(d=1\) partition the interval into consecutive blocks of
orders \(r+s+1\) and \(u+v+1\). Exactly one of the two labels
at the cut is odd. Use Lemma~\ref{lem:odd-branch-interface} to
place the corresponding branch there, then graft the other arm
path by Theorem~\ref{thm:universal-branch-graft}, reflecting if
necessary. This works for either order of the blocks.
\end{proof}

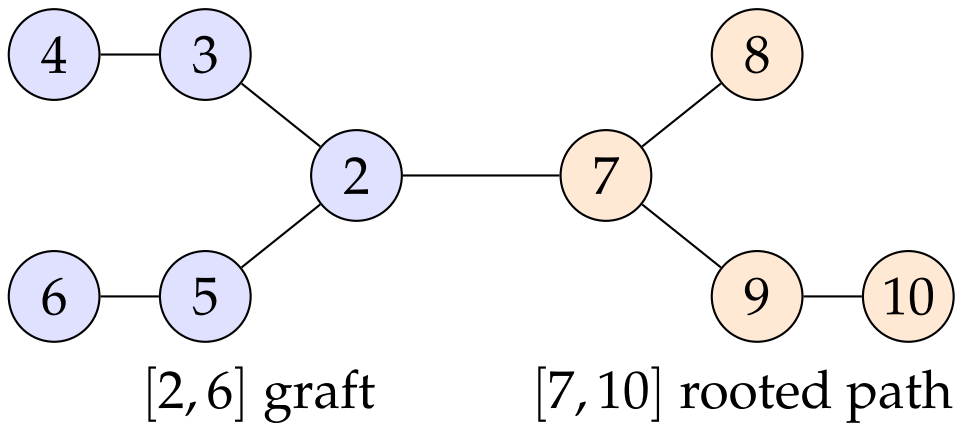
\begin{figure}[htbp]
\centering
\begin{tikzpicture}[font=\small,v/.style={circle,draw,fill=white,inner sep=1pt,minimum size=6mm},a/.style={v,fill=blue!12},b/.style={v,fill=orange!17}]
\node[a] (x) at (0,0) {2}; \node[b] (y) at (1.65,0) {7};
\node[a] (a1) at (-1,.8) {3}; \node[a] (a2) at (-2,.8) {4};
\node[a] (a3) at (-1,-.8) {5}; \node[a] (a4) at (-2,-.8) {6};
\node[b] (b1) at (2.65,.8) {8}; \node[b] (b2) at (2.65,-.8) {9}; \node[b] (b3) at (3.65,-.8) {10};
\draw (a2)--(a1)--(x)--(a3)--(a4) (x)--(y)--(b1) (y)--(b2)--(b3);
\node at (-.65,-1.45) {$[2,6]$ graft}; \node at (2.55,-1.45) {$[7,10]$ rooted path};
\end{tikzpicture}
\caption[Four-leaf tree with adjacent branches]{The tree \(B_{1;2,2;1,2}\) on \([2,10]\). The odd label at the cut is 7. The right branch receives 7 and the left branch receives 2, which is coprime to 7.}
\label{fig:four-leaf-overlap}
\end{figure}

\paragraph{Two arm paths sharing a center.}
On \([a,C]\) choose two legs of a four-leg spider whose lengths
sum to \(t\). The two arm paths can use \([a,a+t]\) and
\([a+t,C]\) whenever \(a+t\) is odd, by
Lemma~\ref{lem:odd-branch-interface}. With mixed leg parities
there are pairs of both sum parities. With four legs of the same
parity every pair works at an odd start. It remains to treat the
two equal-parity families at even starts.

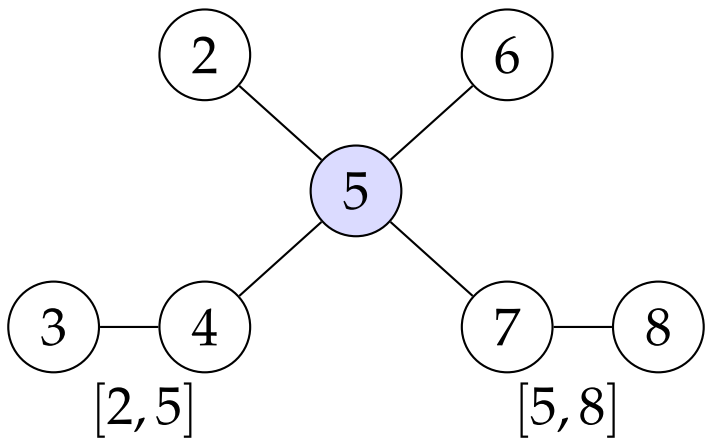
\begin{figure}[htbp]
\centering
\begin{tikzpicture}[font=\small,v/.style={circle,draw,fill=white,inner sep=1pt,minimum size=6mm}]
\node[v,fill=blue!14] (b) at (0,0) {5};
\node[v] (a) at (-1,.9) {2}; \node[v] (c) at (-1,-.9) {4}; \node[v] (d) at (-2,-.9) {3};
\node[v] (e) at (1,.9) {6}; \node[v] (f) at (1,-.9) {7}; \node[v] (g) at (2,-.9) {8};
\draw (b)--(a) (b)--(c)--(d) (b)--(e) (b)--(f)--(g);
\node at (-1.4,-1.45) {$[2,5]$}; \node at (1.4,-1.45) {$[5,8]$};
\end{tikzpicture}
\caption[Four-leg spider on overlapping mixed-arm blocks]{A coprime labeling of $S(1,2,1,2)$ on the even-start interval $[2,8]$. Both mixed-arm paths have an odd extreme at their common root.}
\label{fig:four-spider-overlap}
\end{figure}

\subsection{Four odd legs}
\begin{lemma}[A prime landing for three odd arms]\label{lem:four-spider-landing}
Let $t$ be positive and odd, and let $D$ be even with $2\le D\le2t$. There is an odd prime $q\in[D+1,D+t]$ with $2q>D+t-1$ such that, for every odd integer $b$, the odd-order interval $[b+D+1,b+D+t]$ has a coprime Hamiltonian path starting at $b+q$.
\end{lemma}
\begin{proof}
For odd \(t\ge53\) put
\[
 x=\max\{D+t/4,(D+t-1)/2\}.
\]
Since \(\lfloor x\rfloor\ge27\), Nagura's theorem~\cite{Nagura1952}
gives a prime \(x<q<6x/5\) by application at \(\lfloor x\rfloor\).
The inequality \(D\le2t\) gives
\[
 6x/5=\max\{6D/5+3t/10,3(D+t-1)/5\}\le D+7t/10.
\]
Thus \(2q>D+t-1\), and the two margins of the even label \(b+q\)
are \(q-D-1>t/4-1\) and \(D+t-q>3t/10\).
Take \(k=8\) through \(t=105\), \(k=12\) for \(107\le t<193\)
and \(k=2\lfloor t/32\rfloor\) thereafter. Both margins are at
least \(2k-4\), and \(Q_k>t-1\) follows from \(Q_8=105\),
\(Q_{12}=1155\) and, in the last range, \(t<16k+32<2k^2<Q_k\)
by \eqref{eq:tadpole-primorial}. Apply Lemma~\ref{lem:central-odd-even}.

Here is an exact finite certificate for the smaller odd $t\le51$. Write the interval as $[a,a+t-1]$ with $a$ even, and put $Y=q-D-1$ (even). At $Y=0,t-1$ a consecutive traversal suffices. Otherwise test the following path layouts, with $y=a+Y$ and $c=a+t-1$:
\begin{enumerate}
\item Traverse the reversed prefix from $y$ to $a$ and then $y+1,\ldots,c$, testing $\gcd(a,Y+1)=1$; or the reflected version testing $\gcd(c,t-Y)=1$.
\item For each odd $p$ with $3\le p\le t-Y$, let $h=t-Y-p+2$. Traverse $y,\ldots,y+p-3$, the opened even block $[y+p-2,c]$ from $y+p-2$ to $y+p-1$, and then $y-1,\ldots,a$. Test $\gcd(y-1,p)=1$, and when $h\ge4$ also test that neither endpoint of the block is divisible by $Q_h$. For $h=2$ the consecutive pair suffices. Include the reflected layout, replacing $Y$ by $t-1-Y$.
\end{enumerate}
For each layout, its failure is a disjunction of explicit congruence conditions on $a$: one for each prime factor of the specified jump difference, and, when relevant, one conjunction of residues for each forbidden block endpoint ($a+e\equiv0\pmod{Q_h}$). Combine one failure condition from each layout by recursive search, rejecting incompatible assignments modulo the same prime. By the Chinese remainder theorem, all layouts can fail simultaneously exactly when a compatible selection exists. Thus the absence of a selection proves that the specified offset $Y$ is universally available on even-start intervals. For $t=7$, all four even offsets are also directly available by checking Hamiltonian paths at the fifteen even residues modulo $30$; all possible prime divisors of differences below seven divide $30$.

The verifier \texttt{verify\_four\_leaf\_trees.py} implements these tests and checks, for every odd $t\le51$ and every even $2\le D\le2t$, that some prime $D+1\le q\le D+t$ has a universally available offset and $2q>D+t-1$. This proves the claim for all lengths. The finite check covers translations by congruences, not merely bounded starting labels.
\end{proof}

\begin{theorem}[Four-leg spiders with odd legs]\label{thm:four-spider-odd}
Every spider with four odd leg lengths is uniformly prime.
\end{theorem}
\begin{proof}
The shared-center argument leaves only an even-start interval $[a,C]$. Write the four odd lengths as $L\le r\le s\le t$, and set $D=r+s$. Use Lemma~\ref{lem:four-spider-landing} to choose $q$. The two placements of the shortest leg at opposite ends give possible center labels $a+L$ and $C-L$, both odd, differing by the positive even integer $D+t-L$. Since $2q>D+t-1\ge D+t-L$ and $q$ is odd, this difference cannot be divisible by $q$. Therefore at least one center is coprime to $q$. Orient by signed reflection, if necessary, so that the shortest leg lies at the lower end and the chosen center $b=a+L$ is coprime to $q$.

The shortest leg is consecutive downward from $b$. Give the $r$-leg the consecutive interval $[b+1,b+r]$. The next block $[b+r+1,b+D]$ has odd order $s$ and odd start. The least power of two strictly exceeding $r$ is at most $2r\le D$, so it lands at an odd label in this block, coprime to $b$. Open the block's Hamiltonian cycle at that label (or use the singleton if $s=1$). Finally the block $[b+D+1,b+D+t]$ admits a Hamiltonian path starting at $b+q$ by Lemma~\ref{lem:four-spider-landing}. Its edge to $b$ is coprime. These disjoint arm intervals and the root exhaust the full interval.
\end{proof}

\subsection{Four even legs}
On an even-start interval the construction uses an even center.
Three possible center labels suffice to avoid two prescribed prime
divisors. We first treat the two ways a far arm can fail to have
a Hamiltonian interval.

\begin{lemma}[Even exceptional endpoint with an odd landing]\label{lem:even-exception-odd-landing}
Let $J$ have even order $s\ge4$, and suppose its even endpoint $z$ is divisible by $Q_s$. Every odd label $y\in J$ with $|y-z|\ge3$ is the first label of a coprime Hamiltonian path on $J$.
\end{lemma}
\begin{proof}
Normalize by $i=|x-z|$ for $x\in J$. Since $z$ is divisible by every prime less than $s$, including two, coprimality of distinct labels is equivalent to coprimality of their offsets: any common prime divides their nonzero difference of magnitude less than $s$. Let $Y=|y-z|$, odd and at least three. The interval $[2,s-1]$ is a pair if $s=4$ and is Hamiltonian if $s\ge6$: $Q_{s-2}$ divides neither $2$ nor $s-1$ (for $s=6$ use $Q_4=3$, and for $s\ge8$ use~\eqref{eq:tadpole-primorial}). Take the pair in the prescribed order, or open the even Hamiltonian cycle at $Y$; the final offset is even, since every edge of an even-order coprime Hamiltonian cycle joins opposite parities. Append $1,0$, which are coprime to the preceding offset and to each other. Translate back to $J$.
\end{proof}

\begin{lemma}[Exchange at an odd exceptional endpoint]\label{lem:odd-exception-pair-exchange}
Let $s\ge16$ be even, $z$ odd and $Q_s\mid z$. Exchange the pair $z-3,z-2$ in an adjacent path block below $z$ for the pair $z,z+1$ in $[z,z+s-1]$. The new set
\[
 F^*=\{z-3,z-2\}\cup[z+2,z+s-1]
\]
has a coprime Hamiltonian cycle. If the adjacent leg previously ended with the four consecutive labels $z-4,z-3,z-2,z-1$, replace them by $z-4,z-1,z,z+1$, keeping all its earlier labels.
\end{lemma}
\begin{proof}
The even interval $[z+2,z+s-1]$ has order $s-2$. Since $Q_{s-2}\mid z$ and $Q_{s-2}>s-1$, neither endpoint is divisible by $Q_{s-2}$. By Theorem~\ref{thm:special-even-cycle} it has a cycle with the boundary edge $\{z+2,z+3\}$. Replace this edge by the path
\[
 z+2,\ z-3,\ z-2,\ z+3.
\]
The differences are $5,1,5$, and $z$ is divisible by five. The changed adjacent leg has a jump of difference three from $z-4$ to $z-1$, coprime since $3\mid z$; its other changed edges are consecutive. The two modified sets are disjoint and preserve their sizes and union. The reflected construction applies at a descending boundary.
\end{proof}

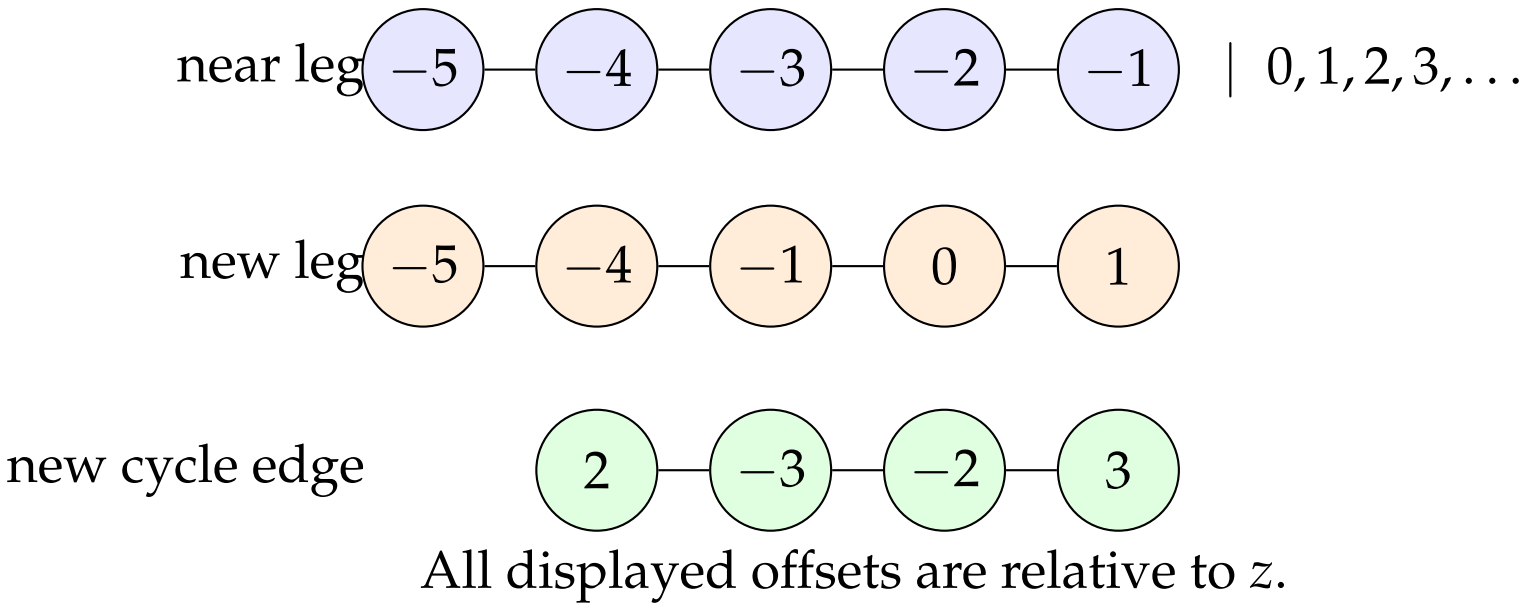
\begin{figure}[htbp]
\centering
\begin{tikzpicture}[font=\small,n/.style={draw,circle,inner sep=1.6pt,minimum size=8mm},old/.style={n,fill=blue!10},new/.style={n,fill=orange!15}]
\node[anchor=east] at (-.25,1.25) {near leg};
\foreach \i/\x/\lab in {0/0/-5,1/1.15/-4,2/2.3/-3,3/3.45/-2,4/4.6/-1}{\node[old] (a\i) at (\x,1.25) {$\lab$};}
\draw (a0)--(a1)--(a2)--(a3)--(a4);
\node[anchor=west] at (5.15,1.25) {$\mid\ 0,1,2,3,\ldots$};
\node[anchor=east] at (-.25,-.05) {new leg};
\foreach \i/\x/\lab in {0/0/-5,1/1.15/-4,2/2.3/-1,3/3.45/0,4/4.6/1}{\node[new] (b\i) at (\x,-.05) {$\lab$};}
\draw (b0)--(b1)--(b2)--(b3)--(b4);
\node[anchor=east] at (-.25,-1.4) {new cycle edge};
\foreach \i/\x/\lab in {0/1.15/2,1/2.3/-3,2/3.45/-2,3/4.6/3}{\node[n,fill=green!12] (c\i) at (\x,-1.4) {$\lab$};}
\draw (c0)--(c1)--(c2)--(c3);
\node at (2.85,-2.1) {All displayed offsets are relative to $z$.};
\end{tikzpicture}
\caption[Pair exchange at an odd exceptional endpoint]{The adjacent leg incorporates the exceptional odd label $z$ and its even successor. The transferred pair replaces one edge of the Hamiltonian cycle on the remaining interval. Lemma~\ref{lem:odd-exception-pair-exchange} verifies all changed edges.}
\label{fig:odd-exception-exchange}
\end{figure}

\begin{lemma}[Three candidate centers of a two-arm path]\label{lem:three-even-centers}
Let $r,s$ be even, $r\ge2$, $s\ge6$, and let $[A,C]$ be an even-start interval of order $r+s+1$. Set $B=A+r$. There are coprime labelings of the path with arms $r,s$ at at least three distinct even center labels in $[B-2,B+4]$. The $s$-leg leaf can always receive $C$; if $r\ge4$ the $r$-leg leaf can also be prescribed $A$.
\end{lemma}
\begin{proof}
It suffices to check $(r,s)=(2,6)$ and $(4,6)$. In the former case prescribe the upper leaf; in the latter prescribe both extremes. For the two orders nine and eleven, all prime divisors of nonzero label differences belong to $\{2,3,5,7\}$. For each of the $105$ even residues modulo $210$, enumerate the coprime paths on the nine or eleven offsets, starting at the lower leaf when prescribed and ending at the upper leaf. At the position of the center, retain the distinct offsets in $[r-2,r+4]$. In each case at least three such offsets occur. The exact finite verifier \texttt{verify\_four\_even\_legs.py} performs this check for all $210$ cases. The residue set is complete by the Chinese remainder theorem.

For larger lengths, use the corresponding small path in the middle interval, and extend each prescribed leaf consecutively by the even number of extra labels on its side. For $r=2$ there is no lower extension; for $r\ge4$ use the $(4,6)$ core and extend the lower leaf by $r-4$ and the upper by $s-6$. The reference label $B$ is unchanged by this allocation, and the center offsets and terminal conditions follow.
\end{proof}

\paragraph{Prime windows for the two far arms.}
For even \(2\le r\le s\) with \(s\ge16\) there is an odd prime
\[
 r+7\le q\le r+s-7.
\]
For \(r=2,4,\ldots,18\) take respectively
\(11,11,13,17,17,19,23,23,29\).
For \(r\ge20\) apply Nagura's theorem~\cite{Nagura1952} at \(r+6\),
using \(6(r+6)/5\le r+s-7\).

\begin{lemma}[A two-terminal core for short even legs]\label{lem:four-even-terminal-core}
Let $2\le r\le s\le14$ be even. On every even-start interval of order $r+s+5$, the spider $S(r,s,2,2)$ has a coprime labeling in which the leaves of the two distinguished length-two legs receive the two extreme labels.
\end{lemma}
\begin{proof}
Use the data file \texttt{four\_even\_terminal\_cores.csv}. Each row specifies $r,s$, an even start residue $a$ modulo $210$, a center offset $x$, the two intermediate offsets $u,v$ of the length-two legs ending at offsets $0,r+s+4$, and the lists of offsets of the $r$- and $s$-legs read outward from the center. There are exactly $28\cdot105=2940$ rows, one for each pair and residue. The verifier checks that every row is a permutation of the required offsets, that every edge has gcd one at the given residue, and that every nonzero edge difference has all its prime factors in $\{2,3,5,7\}$. Thus the gcd tests apply to all actual interval starts in the same residue class. This proves the lemma without a bound on the starting integer.
\end{proof}

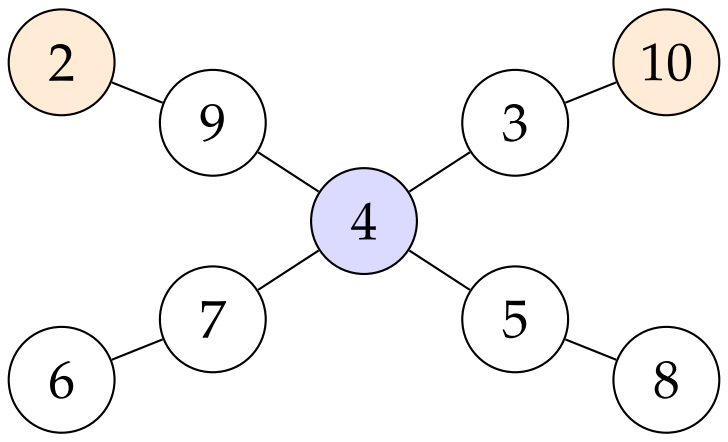
\begin{figure}[htbp]
\centering
\begin{tikzpicture}[font=\small,n/.style={circle,draw,fill=white,inner sep=1pt,minimum size=7mm},t/.style={n,fill=orange!16}]
\node[n,fill=blue!14] (x) at (0,0) {4};
\node[n] (a) at (-1,.65) {9};\node[t] (b) at (-2,1.05) {2};
\node[n] (c) at (1,.65) {3};\node[t] (d) at (2,1.05) {10};
\node[n] (e) at (-1,-.65) {7};\node[n] (f) at (-2,-1.05) {6};
\node[n] (g) at (1,-.65) {5};\node[n] (h) at (2,-1.05) {8};
\draw (x)--(a)--(b) (x)--(c)--(d) (x)--(e)--(f) (x)--(g)--(h);
\end{tikzpicture}
\caption[Two-terminal all-even spider core]{A labeling of $S(2,2,2,2)$ on $[2,10]$ from the residue certificate. The two highlighted terminal labels can be extended consecutively in opposite directions, as in Lemma~\ref{lem:four-even-terminal-core}.}
\label{fig:four-even-terminal}
\end{figure}

\begin{theorem}[Four-leg spiders with even legs]\label{thm:four-spider-even}
Every spider with four positive even leg lengths is uniformly prime.
\end{theorem}
\begin{proof}
The shared-center argument leaves only even-start intervals. Write the leg lengths in order as $a\le b\le c\le d$. If $b\le14$, reserve $c-2$ labels at the lower end and $d-2$ at the upper end of the full interval. The remaining even-start interval has order $a+b+5$. Apply Lemma~\ref{lem:four-even-terminal-core} to $S(a,b,2,2)$, then extend its designated extreme leaves consecutively by the reserved labels.

Henceforth $b\ge16$, so $c,d\ge16$. With $A$ the lower endpoint of the full interval, first allocate the four consecutive arm blocks of sizes $c,a,b,d$, in that order, with one center label $B=A+c+a$ between the two inner blocks. Call the inner blocks near legs and the outer blocks far legs. The near legs and $B$ form a single interval of order $a+b+1$, with even endpoints. Use the prime windows above to choose $q_c$ for $(a,c)$ and $q_d$ for $(b,d)$. If the actual center $x$ is even and $|x-B|\le4$, the proposed jumps to the left and right, of respective differences $q_c,q_d$, land at odd labels in their original far blocks. More precisely, on a side with near length $r$ and far length $s$, the distance of the landing from $B$ in that direction lies in $[r+3,r+s-3]$. Thus it avoids the two innermost labels of the far block, and lies at distance at least three from its outer even endpoint.

On either side regard the interval as increasing outward, by signed reflection when necessary. If its far block is Hamiltonian, it accepts the proposed odd landing. If its outer even endpoint is exceptional, Lemma~\ref{lem:even-exception-odd-landing} provides a path starting at that landing. In the remaining case the inner odd endpoint $z$ is exceptional. Use Lemma~\ref{lem:odd-exception-pair-exchange}, reserving the last four near-leg labels for its repair whenever the near length is at least ten. The modified far block is Hamiltonian and contains the proposed landing. Its adjacent near leg can be extended consecutively up to the reserved four-label repair as soon as the last vertex before this repair has its original extreme label. Repairs on the two different sides involve disjoint sets of labels.

First suppose that no odd-endpoint repair is required on the $a$-side when $a\le8$. For every required repair shorten the corresponding near leg by four temporarily and reserve those four labels. On the truncated middle interval, the shortened $b$-leg has length at least twelve, and the shortened $a$-leg has length at least six if it is shortened. If $a=2$ its lower leaf need not be fixed, because that leg does not need extension. In all other cases prescribe both outer leaves. Lemma~\ref{lem:three-even-centers} gives three distinct even center labels in $[B-2,B+4]$. The reference point $B$ does not move under the shortening on either side. Each prime $q_c,q_d$ is greater than six, so at most one of these three labels is divisible by it. Choose a center coprime to both primes, extend the shortened legs by the prescribed repairs, and join each far-leg path at its indicated landing. All blocks, including their transferred pairs, partition the full interval outside the center.

It remains that the $a$-side, with $r=a\in\{2,4,6,8\}$, has an exceptional inner odd endpoint. Orient this side to the right, write that endpoint as $z$, and use the pair exchange of Lemma~\ref{lem:odd-exception-pair-exchange} for its far block of length $s=c$. On the other side reserve four labels if its exceptional odd endpoint also requires repair. The remaining middle interval originally had upper endpoint $z-1$ and a left even endpoint $H$; the left near length is at least twelve after any shortening. After the exchange its label set is
\[
 [H,z-4]\cup\{z-1,z,z+1\}.
\]
Use these labels in the displayed increasing order as a two-arm path, with center at its required position counting from the left leaf. Its only nonconsecutive edge has difference three from $z-4$ to $z-1$ and is coprime. The unshifted reference center is $B=z-r-1$. We give two choices of actual center, modifying the displayed path by the indicated reversal for the second choice:
\[
\begin{array}{c|c|c|l}
r&\text{first center}&\text{second center}&\text{reversed subpath}\\ \hline
2&z-1&z+1&z-1,z,z+1\\
4&B&B-2&[B-2,B]\\
6&B&B+2&[B,B+2]\\
8&B&B-2&[B-3,B+1]
\end{array}
\]
All of the indicated consecutive subpaths lie in the middle path, and its lower leaf stays fixed. For $r=2$ the new jump is $z-4$ to $z+1$ of difference five. For $r=4,6$ the new boundary jumps have difference three and their endpoints avoid zero modulo three since $B\equiv1,2\pmod3$, respectively. For $r=8$ the jumps have difference five; $B\equiv1\pmod5$, and the smaller endpoints have offsets $B-4,B-3$. These gcd tests use $3,5\mid z$. So both choices give valid middle paths, and the two centers differ by two, with $|x-B|\le4$.

For this repaired short-side far block, use the jump $13$ instead of $q_c$. Since $s\ge16$, $13\mid z$; every center in the table differs from $z$ by a nonzero integer of absolute value at most eleven, so both are coprime to $13$. Directly from the table, $x+13$ lies in $[z+2,z+s-1]$ in every case. Hence it lands in the Hamiltonian modified far block. On the opposite side retain its originally selected prime, which is odd, so at least one of the two candidate centers is coprime to it. Its landing lies in the previously established range, also when that side requires repair. Choose that center, complete any reserved opposite-side repair, and attach both far legs. Signed reflection returns the labels to the original interval.

This treats every combination of Hamiltonian and exceptional far blocks, including two simultaneous odd-endpoint repairs. The label sets have the prescribed sizes and intersect only in the common center of the four arms, and all joining edges have gcd one.
\end{proof}

\begin{corollary}[Every tree with at most four leaves]\label{cor:four-leaf-complete}
Every finite tree with at most four leaves is uniformly prime.
\end{corollary}
\begin{proof}
Paths and the one-vertex tree are immediate. Apply
Corollary~\ref{cor:tripod-upg} for three leaves. For four leaves
the degree identity in Definition~\ref{def:four-leaf-types} gives
the two-branch case of Theorem~\ref{thm:two-branch-complete} or
a spider. Mixed leg parities admit the shared odd center, and
Theorems~\ref{thm:four-spider-odd} and~\ref{thm:four-spider-even}
settle the two remaining cases.
\end{proof}

\section{Five-leaf trees with three branching vertices}\label{nav:sec:five-leaf-trees}
The degree identity in Definition~\ref{def:four-leaf-types} gives three possible branching profiles for a tree with five leaves: one vertex of degree five, one each of degrees four and three, or three vertices of degree three. We first consider the last profile.

\begin{definition}[Three-branch trees]\label{def:three-branch-tree}
Let $T(d,e;r,s,u,v;\ell)$ denote the tree with three degree-three vertices $A_0,B_0,C_0$ on a path, in that order, at respective consecutive distances $d,e$. The two exterior legs at $A_0$ have lengths $r,s$, those at $C_0$ have lengths $u,v$, and the remaining leg at $B_0$ has length $\ell$. All seven parameters are positive integers.
\end{definition}

\begin{figure}[htbp]
\centering
\begin{tikzpicture}[font=\small,v/.style={circle,fill=black,inner sep=2pt},b/.style={circle,fill=blue!65!black,inner sep=3pt}]
\node[b,label=below:$A_0$] (a) at (-2.7,0) {};
\node[b,label=below:$B_0$] (b) at (0,0) {};
\node[b,label=below:$C_0$] (c) at (2.7,0) {};
\draw (a)--(b)--(c);
\node[v] at (-1.8,0) {};\node[v] at (-.9,0) {};
\node[v] at (.9,0) {};\node[v] at (1.8,0) {};
\node[above] at (-1.35,.12) {$d$};\node[above] at (1.35,.12) {$e$};
\draw (a)--(-3.35,.6)--(-4.1,1.1) (a)--(-3.35,-.6)--(-4.1,-1.1);
\draw (c)--(3.35,.6)--(4.1,1.1) (c)--(3.35,-.6)--(4.1,-1.1);
\draw (b)--(0,.65)--(0,1.35);
\foreach \p in {(-3.35,.6),(-4.1,1.1),(-3.35,-.6),(-4.1,-1.1),(3.35,.6),(4.1,1.1),(3.35,-.6),(4.1,-1.1),(0,.65),(0,1.35)}{\node[v] at \p {};}
\node[above left] at (-3.65,.8) {$r$};\node[below left] at (-3.65,-.8) {$s$};
\node[above right] at (3.65,.8) {$u$};\node[below right] at (3.65,-.8) {$v$};
\node[right] at (.12,1) {$\ell$};
\end{tikzpicture}
\caption[Three-branch five-leaf tree]{The paths in $T(d,e;r,s,u,v;\ell)$ have arbitrary positive lengths; the four exterior legs are grouped at the two outer branches.}
\label{fig:three-branch-tree}
\end{figure}
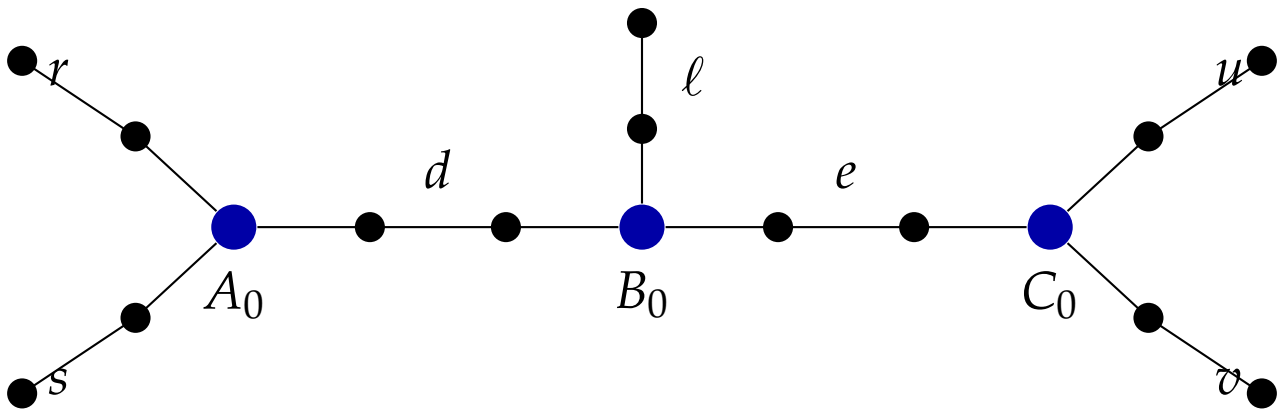

\subsection{Four placements of the middle block}
In \(T(d,e;r,s,u,v;\ell)\) write
\[
 U=r+s+d,\quad V=u+v+e,\quad m=\ell+1,\quad
 \Delta=V-U,\quad N=U+V+m.
\]
Removing \(B_0\) and its middle leg leaves components of orders
\(U,V\). Choose their order on the two ends of \([a,a+N-1]\),
leaving \(m\) consecutive labels for \(B_0\) and its leg.
Put \(B_0\) at either extreme \(x\) of the middle block and run
its leg consecutively. On the side next to \(x\) label the
connector consecutively and use Theorem~\ref{thm:universal-branch-graft}
at its end. On the far side prescribe the nearest label \(x\pm m\)
at the vertex next to \(B_0\). For a connector of length at least
two this is a tripod leaf, so Corollary~\ref{cor:tripod-upg} applies.
For a unit connector use Lemma~\ref{lem:odd-branch-interface},
requiring that prescribed label to be odd.

Thus a placement is accepted when \(\gcd(x,m)=1\) and, for a
unit connector on the far side, \(x+m\) is odd. The four tests are
\[
\begin{array}{c|cccc}
 x-a &U&V+m-1&V&U+m-1\\\hline
 \text{far connector}&e&e&d&d\\
 x-a-U\bmod m&0&\Delta-1&\Delta&-1
\end{array}
\]
Each accepted test supplies a labeling of the whole tree.

\begin{theorem}[Coverage by the four placements]\label{thm:five-leaf-prime-power}
Let \(k\) be the number of distinct prime divisors of \(m\).
The following conditions characterize when the four tests above
cover every starting label. In each such case the tree is uniformly
prime for the stated lengths.

\smallskip
\noindent\emph{If \(m\) is even or both connectors have length at least two,}
the criterion is exactly that of Lemma~\ref{lem:four-residue-pairs} for $m,\Delta$.

\noindent\emph{If \(m\) is odd and at least one connector is a unit,}
exchange the sides so that \(d=1\). The successful cases are
\[
\begin{array}{cc|l}
 &N&\text{condition}\\\hline
 e=1&\text{even}& k=1\\
 e=1&\text{odd}& \text{none}\\
 e\ge2&\text{even}& k=1\ \text{or}\ 
       (k=2\text{ and }\gcd(\Delta(\Delta-1),m)=1)\\
 e\ge2&\text{odd}& k=1\text{ and }\gcd(\Delta-1,m)=1 .
\end{array}
\]
\end{theorem}
\begin{proof}
For each prime \(p\mid m\), a start excludes exactly the columns
in one residue class of the last line modulo \(p\). The Chinese
remainder theorem lets us choose these classes independently.
When \(m\) is even the coprimality test already forces \(x+m\)
odd. When \(m\) is odd we can also prescribe the starting parity
independently of these classes.

In the first regime all four columns are available, so Lemma~\ref{lem:four-residue-pairs} applies to the last line of the table.

Now \(m\) is odd and \(d=1\). The two centers for each fixed block
order have the same parity. If \(N\) is even the two orders give
opposite parities, and if \(N\) is odd they give the same parity.
With two unit connectors we must use an even center. For even
\(N\) this leaves two consecutive residues, while for odd \(N\)
one starting parity leaves no eligible column.

If only \(d=1\), columns 1 and 2 are always eligible. For odd
\(N\) one parity leaves just these two, so coverage requires and
suffices that there be one prime and that the two residues differ
modulo it. For even \(N\) exactly one of columns 3 and 4 is also
eligible. Either triple contains consecutive residues and has
a collision modulo \(p\) precisely when \(\Delta\equiv0,1\pmod p\).
Two primes can therefore block a triple exactly when one of them
allows a collision, and three can always block it.
\end{proof}

In particular \(m\) a power of two suffices without any restriction
on the connectors. For an odd prime power, even total order suffices
even with two unit connectors. Failure of the tests only excludes
this prescription of the four placements. For example, \(T(1,1;2,2,2,2;2)\) has \(m=3\) and \(N=13\).
The tests miss one parity, yet Theorem~\ref{thm:even-middle-free}
gives template complexity two.

\begin{lemma}[Two-terminal tripod attachment with optional overlap]\label{lem:five-leaf-overlap}
In a full labeling interval $[a,C]$ allocate the two exterior arm-path blocks of orders $M=r+s+1$ and $H=u+v+1$ at its lower and upper ends. Choose $i,j\in\{0,1\}$; when $i=1$ require $a+M-1$ odd, and when $j=1$ require $C-H+1$ odd. Put
\[
 p=d-1+i,\qquad q=e-1+j,\qquad
 I=[a+M-i,C-H+j].
\]
Suppose $p,q\ge1$ and the tripod with legs $p,q,\ell$ has a coprime labeling on $I$ with the $p$- and $q$-terminals at its lower and upper extremes, respectively. Then the full tree has a coprime labeling on $[a,C]$.
\end{lemma}
\begin{proof}
The block $I$ is the middle tripod, including the outer branch on its left precisely when $i=1$, and on its right precisely when $j=1$. If an outer branch is not included, its arm path lies in the adjacent disjoint block and Theorem~\ref{thm:universal-branch-graft} joins its branch to the extreme connector label in $I$. If included, its branch is the prescribed odd extreme shared by $I$ and the corresponding arm-path block. Lemma~\ref{lem:odd-branch-interface} labels this block with that branch at the shared label. No other label or vertex is shared. The connector lengths are $p+1-i=d$ and $q+1-j=e$.
\end{proof}

\paragraph{Finite certificates.}
The three tables used below follow one convention. A row gives
an offset permutation and a residue of the start or anchor modulo
\(P=210,2310\) or \(30030\). Check every edge gcd at that
representative and require every prime dividing the edge difference
to divide \(P\). This proves validity throughout the class. A missing
class modulo 210 is covered by all its refinements modulo 2310,
and likewise from 2310 to 30030. This also preserves any test
modulo 210. The tables and checkers are in \texttt{anc/gap}.

\begin{lemma}[Finite two-terminal tripod profiles]\label{lem:five-leaf-terminal-profiles}
The tripod with designated terminal legs $p,q$ and third leg $\ell$ has coprime labelings with its designated leaves at the lower and upper extremes in the following cases:
\begin{enumerate}
\item $(p,q)\in\{(2,2),(1,3)\}$, $1\le\ell\le120$, every start;
\item $(p,q)=(1,2)$, odd $1\le\ell\le119$, every odd start;
\item $(p,q)=(1,1)$, $\ell\in\mathcal E=\{2,4,6,8,10,12,24,26,38\}$, every odd start.
\end{enumerate}
\end{lemma}
\begin{proof}
The \(58{,}495\) rows of \texttt{five\_leaf\_terminal\_tripods.csv}
cover the required starts for all 309 profiles. Each permutation
lists the center and then the three arms outwards. In addition to
the congruence checks, \texttt{verify\_five\_leaf\_trees.py} checks
the designated offsets \(0,p+q+\ell\).
\end{proof}

\begin{proposition}[An obstruction at two prescribed leaves]\label{prop:tripod-terminal-obstruction}
For the tripod with legs \(1,1,2h\), \(h\ge1\), prescribing the two
short leaves at the extremes of \([a,a+2h+2]\) with \(a\) odd
requires an even interior label coprime to both extremes.
For \(h=7\) this fails whenever \(a\equiv12815\pmod{30030}\).
\end{proposition}
\begin{proof}
An odd center leaves \(h+1\) even labels on a path of order \(2h\),
whose independence number is \(h\). Thus the center is even.
At \(a=12815\) the gcd pairs in increasing order of even labels are
\[
 (1,3),(1,13),(5,1),(1,3),(1,7),(11,1),(1,3),(5,1).
\]
Every indicated nonunit divisor divides 30030, so the same
obstruction persists under the stated translations. It concerns
only the assignment of the two extremes.
\end{proof}

\begin{theorem}[Bounded middle leg and unbounded exterior lengths]\label{thm:five-leaf-finite-middle}
Let $1\le\ell\le120$. The tree $T(d,e;r,s,u,v;\ell)$ is uniformly prime in each of the following cases:
\begin{enumerate}
\item $d,e\ge2$ and $\max(d,e)\ge3$;
\item $d=e=2$, with $\ell$ odd or $\ell\in\mathcal E$ from Lemma~\ref{lem:five-leaf-terminal-profiles};
\item $\min(d,e)=1$, $\max(d,e)\ge3$, and the full tree order is even. The same conclusion holds when $\{d,e\}=\{1,2\}$, the order is even, and $\ell$ is odd or belongs to $\mathcal E$.
\end{enumerate}
In all cases the four exterior leg lengths are arbitrary.
\end{theorem}
\begin{proof}
Use Lemma~\ref{lem:five-leaf-overlap}, initially excluding each
outer branch unless its connector has length one. In the latter
case the order is even. Orient by signed reflection so the shared
label is odd, which is possible since the two full extremes have
opposite parities. At an excluded end with an even terminal label
one can include the branch, increasing that terminal length by
one and making its label odd.

If both initial lengths are at least two, extend the \((2,2)\)
profile consecutively at its ends by Lemma~\ref{lem:two-leaf-terminal}.
Otherwise orient the shorter terminal of length one first. With
other length at least three, extend \((1,3)\). With other length
two, use \((2,2)\) if the first label is even, and \((1,3)\)
if only the second is even. If both are odd the interval order
\(\ell+4\) is odd, so use \((1,2)\).

With both lengths one, include every branch at an even end.
Two inclusions give \((2,2)\). One gives \((1,2)\) with odd
extremes and odd \(\ell\), since the initial order is \(\ell+3\).
With no inclusion use \((1,1)\) for \(\ell\in\mathcal E\).
Reversing the terminal order by signed reflection preserves
the odd endpoints whenever required.
\end{proof}

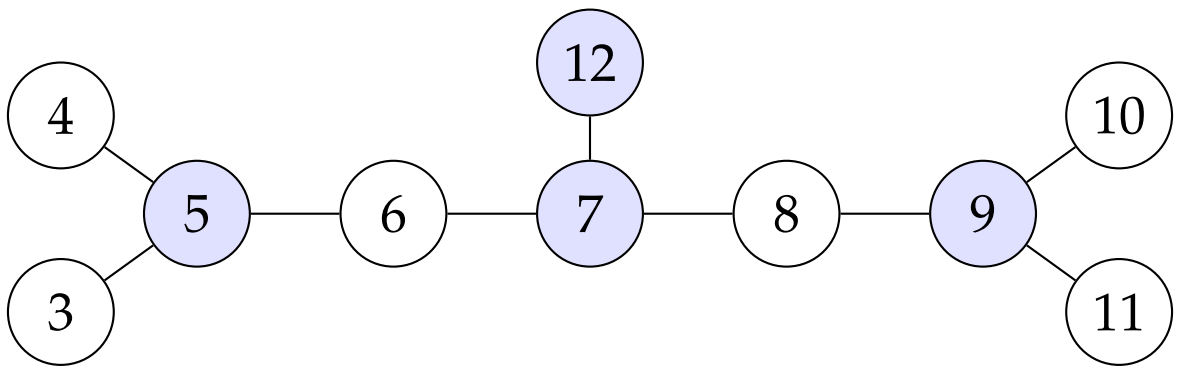
\begin{figure}[htbp]
\centering
\begin{tikzpicture}[font=\small,n/.style={circle,draw,fill=white,inner sep=1pt,minimum size=7mm},m/.style={n,fill=blue!12}]
\node[m] (a) at (-2.6,0) {5}; \node[m] (b) at (0,0) {7};\node[m] (c) at (2.6,0) {9};
\node[n] (x) at (-1.3,0) {6};\node[n] (y) at (1.3,0) {8};
\draw (a)--(x)--(b)--(y)--(c);
\node[n] (a1) at (-3.5,.65) {4};\node[n] (a2) at (-3.5,-.65) {3};
\node[n] (c1) at (3.5,.65) {10};\node[n] (c2) at (3.5,-.65) {11};
\node[m] (z) at (0,1) {12};
\draw (a)--(a1) (a)--(a2) (c)--(c1) (c)--(c2) (b)--(z);

\end{tikzpicture}
\caption[Example of a three-branch five-leaf labeling]{A coprime labeling of $T(2,2;1,1,1,1;1)$ on $[3,12]$. Theorem~\ref{thm:five-leaf-prime-power} also permits arbitrary lengths at the exterior branches and connectors.}
\label{fig:three-branch-labeling}
\end{figure}

\subsection{A sharp window for a movable gap}
Let \(g(n)\) be the least length of a block of consecutive integers
guaranteed to contain an integer coprime to \(n\). For even \(L\ge6\)
put
\[
 H(L)=\max\{3,g(L+1)\},\qquad Q_L=\prod_{3\le p<L,\ p\ {\rm prime}}p.
\]
Writing \(k=\omega_{\rm p}(n)\) for \(n\ge2\), the estimates of
Kanold~\cite{Kanold1967} and Iwaniec~\cite{Iwaniec1978} give
\[
 g(n)\le2^k,\qquad g(n)=O((k\log(2k))^2)=O((\log n)^2),
\]
where the last step uses \(n\ge(k+1)!\).

\begin{theorem}[Sharp bridge window]\label{thm:sharp-bridge-window}
For every even \(L\ge6\), \(H(L)\) is the least width such that
every block of that many integers contains a \(c\) with
\(\gcd(c,L+1)=1\) and a Hamiltonian coprimality graph on
\([c+1,c+L]\).
\end{theorem}
\begin{proof}
Write \(n=L+1\). The width must be at least \(g(n)\).
Taking \(c+1\) divisible by \(nQ_L\) defeats both positions
\(c,c+1\): the first gap fails Theorem~\ref{thm:interval-hamiltonicity}
and the second bridge fails.

We have \(H(L)<L\). Indeed, with at most two distinct prime
divisors Kanold gives at most four, and with \(k\ge3\) the product
of the first \(k\) odd primes starts at 105 and more than doubles
at each step. All gap endpoints in the window therefore lie in
an interval of span less than \(2L-1<Q_L\) by
\eqref{eq:tadpole-primorial}. They are distinct, so at most one
position has a non-Hamiltonian gap. Choose a coprime bridge.
If its gap fails, we need a second coprime bridge in the window.

For prime \(n\), any three consecutive positions supply two.
For composite \(n\), every prime dividing \(n\) is less than \(L\).
Thus a failed gap forces \(c\equiv-1\) or \(1\) modulo every
prime dividing \(n\), with the same sign throughout, according as
\(Q_L\mid c+1\) or \(Q_L\mid c+L\). In the first case both
\(c-1,c+2\) are coprime to \(n\), and in the second both
\(c+1,c-2\) are. At least one of the indicated alternatives lies
in the window, which has length at least three.
\end{proof}

\begin{lemma}[Movable even gap]\label{lem:even-gap-extension}
Suppose a coprime labeling on \([a,b]\) gives vertices \(x,t\)
labels \(b,T\), respectively, allowing \(x=t\). Attach new paths
of lengths \(R,L\) at \(x,t\), where \(L\ge6\) is even.
If for some \(H(L)\) consecutive indices \(j\) in \([0,R-1]\)
the gap
\[
 G_j=[b+j+1,b+j+L]
\]
contains a label coprime to \(T\) for each such \(j\), the
labeling extends to \([a,b+R+L]\) with the \(R\)-tip maximal.
\end{lemma}
\begin{proof}
Choose \(c=b+j\) by Theorem~\ref{thm:sharp-bridge-window}.
Use the new labels outside \(G_j\) in increasing order on the
\(R\)-path. Its bridge \(c,c+L+1\) is coprime. Open a Hamiltonian
cycle of \(G_j\) at a label coprime to \(T\) to obtain the other
path. The bound on \(j\) keeps the largest label outside the gap.
The sharp width concerns this bridge and cycle requirement alone.
\end{proof}

\subsection{Complementary placements for two-terminal tripods}
\begin{theorem}[One long terminal]\label{thm:one-long-terminal-tripod}
Let \(\ell\ge64\), \(h=\ell\bmod2\), \(L=\ell-h\), and
\(R_\ell=h+H(L)\). A tripod with lengths \(p,q,\ell\), where
\(p,q\ge1\) and \(\max(p,q)\ge R_\ell\), admits a coprime labeling
on every interval of its order with the \(p,q\) leaves at the
lower and upper extremes, respectively.
\end{theorem}
\begin{proof}
By signed reflection assume $q\ge R_\ell$, with the specified $p$-leaf at the lower label $a$ and the $q$-leaf at the upper label $C$. Put $B=a+p$ and $m=\ell+1$.

Two elementary placements are available. If $\gcd(B,m)=1$, give the path between the designated leaves the consecutive labels from $a$ through $B$ followed by $B+m,\ldots,C$. Assign the branch $B$ and its third leg the consecutive labels $B+1,\ldots,B+\ell$. If $\gcd(B-1,m)=1$, instead take the path from $a$ through $B-1$, followed by $B+\ell,\ldots,C$; the branch is $B+\ell$, and its third leg uses the intervening labels in decreasing order. In both placements the only nonconsecutive edge on the two-terminal path has difference $m$. It suffices to treat failure of both gcd tests.

For even \(\ell\), choose a prime \(P\mid\gcd(B-1,m)\).
It is odd and proper in \(m\), since the other test also fails.
Label the path to the branch consecutively through \(B\), and
put \(U=T=B\).

For odd \(\ell\), label the path through \(B-1\) consecutively.
Use the following three labels for the branch, right stub and
third-leg stub, and choose the indicated prime.
\[
\begin{array}{c|ccc|l}
 &\text{branch}&U&T& P\text{ divides}\\\hline
 B\text{ even}&B+1&B+2&B&\gcd(B-1,m)\\
 B\text{ odd}&B&B+2&B+1&\gcd(B,m)
\end{array}
\]
The only nonunit step joins odd labels at distance two.
In both rows \(P\) is odd and \(P\nmid T\), as in the even case.

Apply Lemma~\ref{lem:even-gap-extension} with \(b=U\) and
\(R=q-h\ge H(L)\). For \(0\le j<H(L)\) put \(w=U-T+j\).
The least positive power of \(P\) exceeding \(w\) lies in
\((w,w+L]\). Indeed \(P\le L\), so this is clear if \(P>w\).
Otherwise the power is at most \(Pw\). For
\(k=\omega_{\rm p}(L+1)\le3\) we have \(w\le9\), hence \(P\le7\)
and \((P-1)w\le54\). For \(k\ge4\),
\[
 w(w-1)\le(2^k+1)2^k\le L,
\]
since \(L+1\) is at least the product of the first \(k\) odd primes,
starting at 1155 for \(k=4\) and growing by a factor exceeding four.
Adding the chosen power to \(T\) gives the required gap label.
\end{proof}

\begin{figure}[htbp]
\centering
\begin{tikzpicture}[font=\small,n/.style={circle,draw,fill=white,inner sep=1pt,minimum size=7mm},r/.style={n,fill=blue!12},g/.style={draw,rounded corners,fill=green!10,minimum height=.8cm,align=center}]
\node[n] (a) at (-4,0) {$B-1$};
\node[r] (b) at (-2.55,0) {$B+1$};
\node[n] (u) at (-1.15,0) {$U$};
\node[n] (j) at (.4,0) {$U+j$};
\node[n] (r) at (4.05,0) {$U+j+L+1$};
\node[n] (t) at (-2.55,-1.2) {$T$};
\draw (a)--(b)--(u)--(j) (b)--(t);
\node[g] (G) at (2.2,-1.2) {even gap $G_j$\\length $L$};
\draw[orange!85!black,thick] (j) to[bend left=18] node[above] {$L+1$} (r);
\draw[blue!65!black,thick] (t)--node[below] {$P^k$} (G);
\node at (-2.4,.65) {$B$ even};
\end{tikzpicture}
\caption[Complementary prefix and a single even gap]{In the odd-middle-leg case with an even canonical branch label $B$, the two stubs have $T=B$, $U=B+2$. A power of an odd prime dividing $B-1$ but not $T$ enters the even gap. The backbone crosses the gap by a coprime jump of difference $L+1$ (the drawing shows $j\ge1$).}
\label{fig:complementary-gap}
\end{figure}
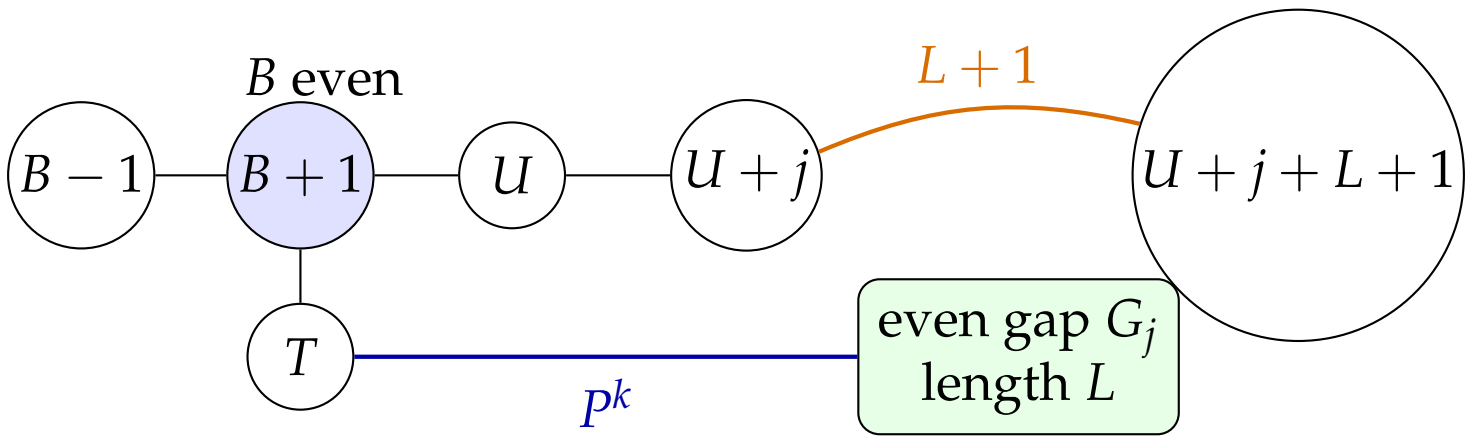

\begin{lemma}[Moving the branch for an odd leg]\label{lem:tripod-movable-gap}
Let \(\ell\ge65\) be odd, \(p\ge3\), \(q\ge8+g(\ell+1)\).
On an interval \([a,C]\) of the tripod's order the same terminal
prescription is possible if \(B=a+p\) is odd.
\end{lemma}
\begin{proof}
Put \(J=g(\ell+1)\). We have \(7+J\le\ell/2\) by Kanold. With at most three distinct prime divisors \(J\le8\), and for
four or more the primorial lower bound starts at 210 and more than doubles at each step. Choose \(8\le j\le7+J\) with
\(\gcd(B+j,\ell+1)=1\). Then \(j\) is even and \(j<q\).
Label the terminal path increasingly outside
\(G_j=[B+j+1,B+j+\ell]\). Its bridge is coprime and the gap has
even endpoints.
The branch label can be varied while fixing both terminal labels and the gap. For any $h\in\{0,1,2\}$ reverse the consecutive seven-label segment $[B-h,B-h+6]$ of the backbone path when both of its boundary edges remain coprime. The segment and both boundary edges exist before the gap and away from the two prescribed leaves because $p\ge3$ and $j\ge8$. Its boundary differences are seven, and it is permissible if $B-h\not\equiv0,1\pmod7$. At least one of the three choices is permissible. The resulting branch label is $B+6-2h$, distinct from $B$ and of the same parity. Hence there are two branch candidates at distance at most six.

By Nagura's theorem~\cite{Nagura1952}, choose an odd prime
\[
 j+\ell/3< P\le j+2\ell/3.
\]
Indeed $j+\ell/3>25$ and $6(j+\ell/3)/5\le j+2\ell/3$ since $j\le\ell/2$. The prime exceeds six, so at least one branch candidate $x$ is coprime to $P$. Its landing $y=x+P$ belongs to $G_j$, with lower and upper margins respectively greater than $\ell/3-7$ and at least $\ell/3-6$.

Since \(x\) is odd, \(y\) is even. Take \(k=8\) for
\(\ell\le105\), \(12\) for \(107\le\ell<193\), and
\(2\lfloor\ell/32\rfloor\) thereafter. As in
Lemma~\ref{lem:four-spider-landing}, \(Q_k>\ell-1\), and
both margins exceed \(2k-4\). Lemma~\ref{lem:central-odd-even}
gives a Hamiltonian path starting at \(y\), completing the third leg.
\end{proof}

\begin{corollary}[Long connectors]\label{cor:five-leaf-one-long-connector}
For \(\ell\ge64\) and arbitrary exterior arms, \(T(d,e;r,s,u,v;\ell)\)
is uniformly prime in either case:
\begin{enumerate}
\item \(\max(d,e)\ge1+R_\ell\) and either \(\min(d,e)\ge2\)
or the full order is even;
\item \(\ell\) is odd and \(\min(d,e)\ge9+g(\ell+1)\).
\end{enumerate}
\end{corollary}
\begin{proof}
In Lemma~\ref{lem:five-leaf-overlap} exclude both outer branches
except at a unit connector, where even order permits an odd shared
label by orientation. Theorem~\ref{thm:one-long-terminal-tripod}
applies in the first case. In the second, on the middle interval
\([a,C]\) put \(p=d-1,q=e-1\). The two reference labels
\(a+p\) and \(-C+q=-(a+p+\ell)\) have opposite parity.
Use Lemma~\ref{lem:tripod-movable-gap} in the odd orientation.
The second condition uses \(g(\ell+1)\) whereas the first uses
\(g(\ell)\) for odd \(\ell\).
\end{proof}

\subsection{Moving the gap to an exterior leg}
We now place the bridge on an exterior arm or on a connector
of a larger core. In both constructions the tip label \(T\)
satisfies \(210\nmid T\), so at least one prime in
\(\mathcal P=\{2,3,5,7\}\) is coprime to \(T\).

\begin{lemma}[Uniform extension from a short stub]\label{lem:short-stub-window}
In the setting of Lemma~\ref{lem:even-gap-extension} assume
\(210\nmid T\) and \(0\le b-T\le D\le31\).
For every nonnegative even \(L\) the extension exists when
\(R\ge F_D(L)\), with a zero length interpreted as no extension.
For \(L>0\) set \(h_L=L\) if \(L=2,4\), and \(h_L=H(L)\)
otherwise. Put
\[
 W_D(h)=\max_{\substack{0\le t\le D,\ t\in\mathbb Z\\P\in\mathcal P}}
 \bigl(\min\{P^i:i\ge1,\ P^i\ge t+h\}-t\bigr).
\]
Then one may take
\[
 F_D(L)=
 \begin{cases}
 0,&L=0,\\
 H(L),&L\ge100\text{ or }(L\ge64,\ D\le14),\\
 h_L+\max\{0,W_D(h_L)-L\},&\text{otherwise}.
 \end{cases}
\]
In the last case \(F_D(L)\le103\).
\end{lemma}
\begin{proof}
For \(L=0\) extend consecutively. Otherwise put \(t=b-T\)
and choose \(P\in\mathcal P\) coprime to \(T\).
In the middle case take \(0\le j<H(L)\) and \(w=t+j\).
We need a power of \(P\) in \((w,w+L]\).
If \(L+1\) has at most three distinct prime divisors,
then \(H(L)\le8\). For \(D\le14\) we have \(w\le21\), so
\(32,27,25,49\) work for the four primes respectively.
For \(L\ge100\) and \(w\le38\), use \(64,81,49\) for
\(2,3,7\), and use 25 for \(w<25\) or 125 otherwise for 5.
For \(k=\omega_{\rm p}(L+1)\ge4\),
\(6w\le6(30+2^k)\le L\) by the odd-prime product bound
in Theorem~\ref{thm:one-long-terminal-tripod}. Thus \(P\) itself or the least power exceeding \(w\),
which is at most \(7w\) when \(w\ge P\), works.
Lemma~\ref{lem:even-gap-extension} applies.

For the last case take the least power \(q\) of \(P\) at least
\(t+h_L\). Starting at \(j_0=\max(0,q-t-L)\), the next
\(h_L\) positions, including \(j_0\), all put \(T+q\) in the
gap and have \(j<R\). For \(L\ge6\) apply the movable-gap lemma.
For \(L=2,4\) the first and last positions put \(T+q\) at
opposite ends of the gap. Their bridge labels differ by \(L-1\),
so at least one is coprime to the prime \(L+1\). Traverse that
gap consecutively from \(T+q\).

Here \(L<100\), so \(L+1\) has at most two distinct odd prime
factors and \(h_L\le4\). Since \(t+h_L\le35\), the powers
\(64,81,49\) bound \(q\) for \(2,3,7\). For 5 the only possibility
above 25 is 125, requiring \(t\ge22\). Thus \(W_D(h_L)\le103\),
and \(h_L\le L\) proves the claim.
\end{proof}

\begin{lemma}[Small two-branch cores with an accessible stub]\label{lem:exterior-gap-core}
Let $H_{d,s,h;k}$ be the tree with a backbone from a left terminal through a branch $B_0$ at distance one, to a branch $A_0$ at distance $d$ from $B_0$, and then to a right terminal at distance $k$ from $A_0$. It has one leg of length $h$ at $B_0$ (the middle stub) and one of length $s$ at $A_0$. For the profiles in the following table, for every integer start $a$ there is a choice of $1\le k\le4$ and a coprime labeling on $[a,a+1+d+s+h+k]$ with the backbone terminals at the two extremes and the middle stub tip label $T$ not divisible by $210$. Here a range $1\!:\!v$ denotes all positive integers at most $v$.
\[
\begin{array}{c|l|l}
 d & h=1\text{ allowed }s &h=2\text{ allowed }s\\\hline
1 & 1\!:\!9,11,15,17 &1\!:\!8,10,12,14,16,18,20\\
2 & 1\!:\!7 &1\!:\!10,12,14,16,18,20\\
3 & 1\!:\!7 &1\!:\!8,10,12,14,16,18,20\\
4 & 1\!:\!3 &1\!:\!8,10,12,13,14,16,18,20
\end{array}
\]
For $1\le d\le3$, $1\le s\le7$, and both $h=1,2$, one can always use $k=1$.
\end{lemma}
\begin{proof}
The \(18{,}384\) rows of \texttt{exterior\_gap\_cores.csv}
cover all 87 profiles. Each lists the backbone, middle stub and
remaining leg in order. The checker \texttt{verify\_complementary\_gaps.py}
verifies the terminal offsets, stub exclusion modulo 210 and
congruence cover, including \(k=1\) and order at most 15 in the
smaller range, and order at most 32 throughout.
\end{proof}

\begin{theorem}[Exterior gap with short connectors]\label{thm:five-leaf-exterior-gap}
In \(T(d,e;r,s,u,v;\ell)\) put \(h=1\) for odd \(\ell\)
and \(h=2\) otherwise, and set \(L=\ell-h\). Suppose \(e\ge2\)
or the full order is even. For arbitrary \(u,v\) the tree is
uniformly prime if either
\begin{enumerate}
\item \(d\le3,\ s\le7,\ r\ge1+F_{14}(L)\), or
\item \((d,s,h)\) occurs in Lemma~\ref{lem:exterior-gap-core}
and \(r\ge4+F_{31}(L)\).
\end{enumerate}
\end{theorem}
\begin{proof}
Place the opposite arm path of order \(u+v+1\) first.
For \(e\ge2\) reserve the next \(e-2\) labels for the left
terminal extension and start the core immediately afterwards.
For \(e=1\) orient the interval so that the inner extreme of
the arm path is odd, and start the core at this shared label.
In either case the core start is fixed before choosing \(k\).
Its order gives \(b-T\le14\) or \(31\), respectively, in
the two numbered ranges. Apply Lemma~\ref{lem:short-stub-window}
with \(R=r-k\) and the given \(L\).
For \(e\ge2\) extend the left terminal down through the reserved
labels and use Theorem~\ref{thm:universal-branch-graft} at the
opposite block. For \(e=1\) use Lemma~\ref{lem:odd-branch-interface}
at the shared branch. These operations use the full interval once.
\end{proof}

\begin{figure}[htbp]
\centering
\begin{tikzpicture}[font=\small,n/.style={circle,fill=black,inner sep=2pt},b/.style={circle,fill=blue!65!black,inner sep=3pt}]
\node[b,label=below:$C_0$] (c) at (-3.4,0) {};
\node[b,label=below:$B_0$] (b) at (-.9,0) {};
\node[b,label=below:$A_0$] (a) at (1.5,0) {};
\node[n,fill=blue!70!black,label=below:terminal] (l) at (-2.3,0) {};
\draw (c)--(l)--(b)--(a);
\node[above] at (-1.95,.13) {$e$};\node[above] at (.3,.13) {$d$};
\draw (c)--(-4.1,.6)--(-4.7,1.02) (c)--(-4.1,-.6)--(-4.7,-1.02);
\draw (a)--(2.1,-.7)--(2.75,-1.13);
\node[right] at (2.2,-1.02) {$s$};
\node[n,fill=blue!70!black,label=left:$T$] (t) at (-.9,.75) {};
\draw (b)--(t);
\node[n,fill=green!55!black] (t1) at (-.9,1.35) {};
\node[n,fill=green!55!black] (t2) at (-.25,1.35) {};
\draw[blue!70!black,thick] (t)--node[left] {$P^k$} (t1);
\draw[green!40!black,thick] (t1)--(t2)--(.45,1.35);
\node[right] at (.45,1.35) {$\cdots$};
\node[n,fill=blue!70!black,label=above:$b$] (r0) at (2.35,0) {};
\node[n,fill=green!55!black] (r1) at (3.1,0) {};
\node[n,fill=green!55!black] (r2) at (4.15,0) {};
\draw (a)--(r0)--(r1);
\draw[orange!85!black,thick] (r1) to[bend left=28] node[above] {$L+1$} (r2);
\draw (r2)--(4.6,0);\node[right] at (4.6,0) {$\cdots$};
\end{tikzpicture}
\caption[The gap moved into an exterior leg]{The finite two-branch core contains the middle stub with terminal $T$ and an exterior stub with terminal $b$. An even gap extends the middle stub, while the exterior path crosses that numerical gap. The other outer branch uses an independent graft.}
\label{fig:exterior-gap-tree}
\end{figure}
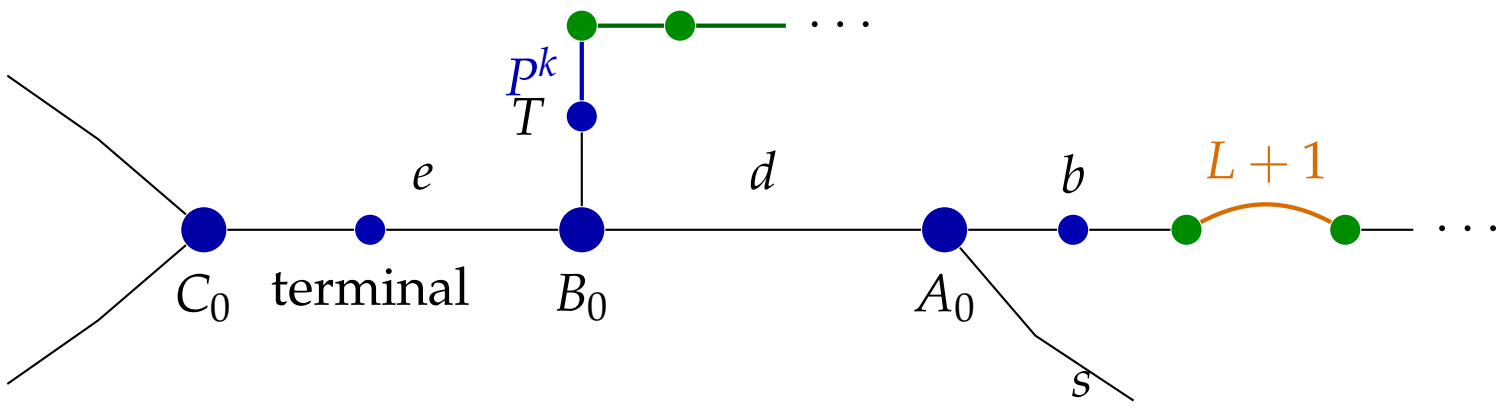

\subsection{Two-sided cores without an order parity condition}
Keeping the adjacent outer branch inside the core avoids prescribing
an odd shared label. The anchor below fixes the start after varying
the length of the left stub.

\begin{lemma}[Two-sided finite cores]\label{lem:two-sided-five-leaf-cores}
Put $h\in\{0,1\}$. A backbone from a left terminal to a branch $C_0$, then to $B_0$, then (when present) to $A_0$, and finally to a right terminal has successive lengths $j,1,d,k$, where $d=1$ or $0$; for $d=0$ omit $A_0$ and its leg. Attach a leg of length $v$ at $C_0$, a stub of length $h$ at $B_0$ (length zero means $B_0$ itself), and, when $d=1$, a leg of length $s$ at $A_0$. For every integer anchor $z$, one may choose $j,k$ and label this core consecutively as a set on an interval starting at $z-j$, with its two backbone terminals at the numerical extremes, and with the middle-stub tip $T$ not divisible by $210$. Writing $b$ for the upper extreme, the following simultaneous bounds are valid:
\[
\begin{array}{c|l|c|c|c}
 d & \text{leg conditions}&j\le&k\le&b-T\le\\\hline
 1&1\le s,v\le4&1&1&12\\
 1&1\le s,v\le5&2&2&14\\
 1&1\le s,v\le7&4&4&22\\
 0&s=0,\ 1\le v\le9&1&1&12\\
 0&s=0,\ 1\le v\le10&2&3&14\\
 0&s=0,\ 1\le v\le13&4&4&16
\end{array}
\]
\end{lemma}
\begin{proof}
The \(26{,}050\) rows in \texttt{two\_sided\_five\_leaf\_cores.csv}
cover 124 profiles. Each lists the backbone, middle stub, right
exterior leg if present, and left exterior leg. The checker
\texttt{verify\_two\_sided\_cores.py} applies the congruence
test to the anchor \(z\), using \(z-j\) as the actual start.
It verifies both terminal offsets, the three simultaneous bounds
and \(210\nmid T\), including \(T\) at \(B_0\) when \(h=0\).
\end{proof}

\begin{theorem}[One or two adjacent connectors]\label{thm:five-leaf-two-sided-adjacent}
For \(T(d,1;r,s,u,v;\ell)\) put \(L=\ell-(\ell\bmod2)\).
Each line below suffices for uniform primality, for both order
parities. In the last three lines \(r,s\) are arbitrary.
\[
\begin{array}{c|c|c|l}
 &\text{short legs}&\text{left arm}&\text{right side}\\\hline
 d=1&s,v\le4&u\ge1&r\ge1+F_{12}(L)\\
 d=1&s,v\le5&u\ge2&r\ge2+F_{14}(L)\\
 d=1&s,v\le7&u\ge4&r\ge4+F_{22}(L)\\\hline
 d\ge2&v\le9&u\ge1&d\ge2+F_{12}(L)\\
 d\ge2&v\le10&u\ge2&d\ge4+F_{14}(L)\\
 d\ge2&v\le13&u\ge4&d\ge5+F_{16}(L)
\end{array}
\]
\end{theorem}
\begin{proof}
For a full interval starting at \(a\), use anchor \(z=a+u\)
and stub length \(h=\ell-L\) in Lemma~\ref{lem:two-sided-five-leaf-cores}.
The first three lines use the core containing \(A_0\), the
last three the core omitting it. Extend the left terminal down
by \(u-j\) steps to \(a\). At the upper terminal and the middle
stub apply Lemma~\ref{lem:short-stub-window} with lengths \(R,L\),
where \(R=r-k\) in the first group and \(R=d-1-k\) in the second.
The bounds on \(k,b-T\) give \(R\ge F_D(L)\) in each line.
In the second group the remaining block of \(r+s+1\) labels is
attached by Theorem~\ref{thm:universal-branch-graft}, completing
the connector with its last edge. All thresholds involving \(F_D\)
are \(O((\log(L+2))^2)\).
\end{proof}

For example \(H(100)=3\), since \(g(101)=2\). The first line
therefore covers \(T(1,1;4,1,100,1;100)\) of odd order 209.

\begin{figure}[htbp]
\centering
\begin{tikzpicture}[n/.style={circle,fill=blue!70!black,inner sep=2.4pt},g/.style={circle,fill=green!50!black,inner sep=2.2pt},font=\small]
\node[n,label=above:$C_0$] (c) at (-2.2,0) {};
\node[n,label=above:$B_0$] (b) at (0,0) {};
\node[n,label=above:$A_0$] (a) at (2.2,0) {};
\node[n,label=below:$z-j$] (l) at (-3.3,0) {};
\node[n,label=below:$b$] (r) at (3.3,0) {};
\node[n,label=right:$T$] (t) at (0,-.8) {};
\draw[thick] (l)--(c)--(b)--(a)--(r);
\draw (c)--(-2.8,1.05) node[above] {$v$};
\draw (a)--(2.8,1.05) node[above] {$s$};
\draw (b)--(t);
\node[g] (left) at (-4.05,0) {};
\draw[green!50!black,thick] (l)--(left)--(-4.7,0);
\node[left] at (-4.7,0) {$\cdots$};
\node[g] (r1) at (4,0) {};
\node[g] (r2) at (5,0) {};
\draw[green!50!black,thick] (r)--(r1);
\draw[orange!85!black,thick] (r1) to[bend left=25] node[above] {$L+1$} (r2);
\draw[green!50!black,thick] (r2)--(5.45,0);
\node[right] at (5.45,0) {$\cdots$};
\node[draw,rounded corners,fill=green!10,align=center] (gap) at (1.45,-1.38) {even gap\\length $L$};
\draw[blue!70!black,thick] (t)--node[below left] {$P^i$} (gap);
\node at (-3.85,.65) {$u-j$};
\end{tikzpicture}
\caption[Two-sided core for adjacent branches]{The full three-branch core has prescribed lower and upper terminal labels; the left arm is extended below it and the right arm crosses the even gap used for the middle leg. For $h=0$, $T$ is the middle branch itself rather than a separate stub vertex.}
\label{fig:five-leaf-two-sided-core}
\end{figure}
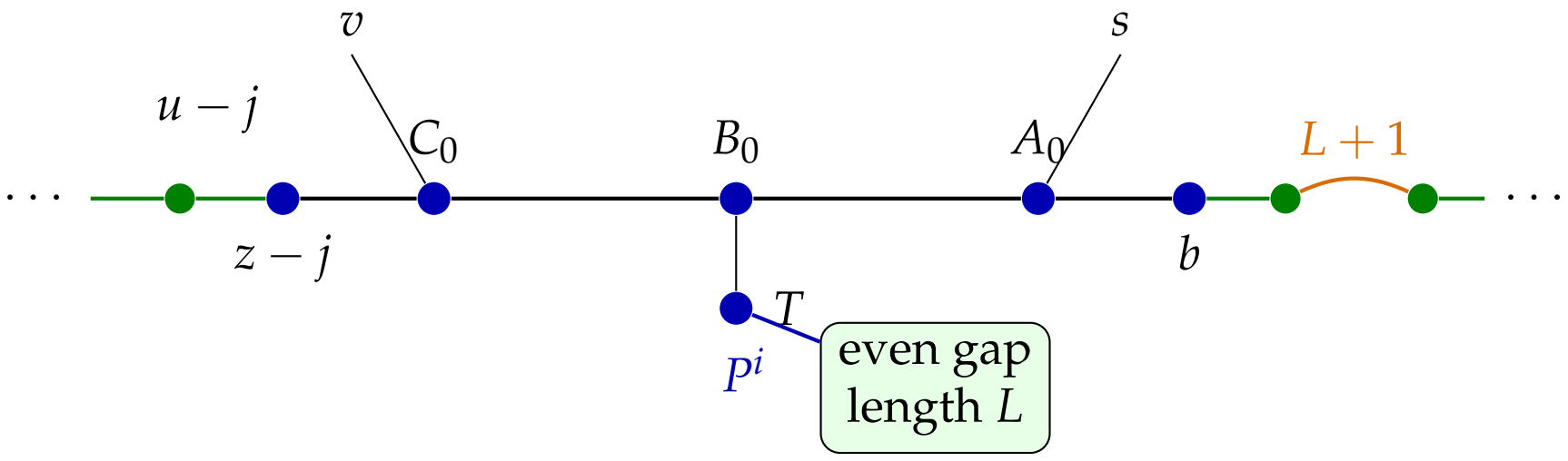

\subsection{Four templates for adjacent branches}\label{sec:adj-four}
For the trees of Definition~\ref{def:three-branch-tree}, the two unit connectors admit an exact template count in the following parity class.
\begin{theorem}[Four templates for even exterior legs]\label{thm:adj-four}
For all integers $a,b,c,d\ge 1$ and $k\ge0$,
\[
\tau\bigl(T(1,1;2a,2b,2c,2d;2k+1)\bigr)=4.
\]
In particular, each such tree is uniformly prime.
\end{theorem}
\begin{proof}
Write $X,O,Y$ for the three branch vertices in path order. The order is $n=4+2(a+b+c+d+k)$. We use Definition~\ref{def:offset-template}, writing $s$ for the starting integer.

Give $O$ sign $+1$ and alternate signs along edges. The three branch vertices contribute $-1$, the even arms zero and the middle arm $-1$. The sum is $-2$, so the color classes have different sizes. As $n$ is even, any template has an edge of even difference, since otherwise the two offset parities would give equal color classes. Such an edge excludes one entire parity of starts.

If one template covered an entire parity, every edge incident to an even label would have difference one. An even difference fails immediately, and for an odd prime factor of a larger difference one can choose a start of the prescribed parity making that label divisible by the prime. The even labels would thus occupy $n/2$ independent vertices of degree at most two, since a label has at most two consecutive neighbors. Deleting $X,O,Y$ leaves paths of combined independence number $a+b+c+d+k+1=n/2-1$. Thus each parity needs at least two templates. 

It suffices to construct two templates for odd starts. Replacing each offset $x$ by $n-1-x$ changes the coprimality test at even $s$ to the original test at $1-n-s$, an odd integer. One may make it positive by adding a multiple of $n!$, since all edge differences are below $n$.
Appendix~\ref{app:adj-four} constructs the required two odd-start templates by a computer-assisted residue cover. The finite checks concern path prefixes and extension blocks, so no bound on the order is needed.
\end{proof}

\subsection{Adjacent branches with an even middle leg}\label{sec:even-middle}
Write
\[
 F(r,s,u,v;\ell)=T(1,1;r,s,u,v;\ell).
\]
Denote the outer branches by $X,Y$ and their common neighbor by $O$. An offset row lists $O,X,Y$ first and then the five legs in parameter order, each from the branch outward.

\paragraph{Changing two terminal lengths.}
Suppose a cover uses offsets \(0,\ldots,N-1\), with two designated
pendant tips at \(0,N-1\), respectively, in every row. Change their
lengths by \(a,b\), keeping both positive. For positive increments
append consecutive offsets below zero and above \(N-1\), respectively.
For negative increments delete the corresponding terminal vertices,
provided these remove exactly the lowest \(-a\) or highest \(-b\)
offsets in every row. The resulting interval is \([-a,N-1+b]\).
Translate by \(a\). This preserves coverage because the new edges
are unit steps and every surviving edge is tested at the same
shifted start \(s+a\). A nonpositive shifted start can be increased
by a multiple of \(N!\) without changing any test.

\begin{theorem}[Two freely varying exterior legs]\label{thm:even-middle-free}
If $\ell=2$ and at least two of $r,s,u,v$ equal 2, then
$\tau(F(r,s,u,v;\ell))=2$. The remaining two lengths are arbitrary positive integers.
\end{theorem}
\begin{proof}
Begin with all five lengths equal to 2. Designate two exterior legs as variable. Up to relabeling branches and their legs, these are either the first two or the first and third. Use the following pairs, where each two-entry column after the first gives one leg.
\[
\begin{array}{c|c|ccccc}
\text{Variable legs}&(O,X,Y)&r&s&u&v&\ell\\ \hline
1,2 &(7,10,4)&1,0&11,12&3,2&5,6&8,9\\
    &(3,2,6)&1,0&11,12&7,8&9,10&4,5\\ \hline
1,3 &(7,4,10)&1,0&3,2&11,12&9,8&6,5\\
    &(3,2,6)&1,0&11,10&9,12&7,8&4,5
\end{array}
\]
All edge differences are $1,3$ or $9$. In either pair the first row has nonunit edges only at offsets congruent to $1$ modulo 3. Those of the second row lie in classes $0,2$. Thus no start invalidates both rows.

The variable tips carry \(0,12\) in both rows, so the terminal
operation allows either length to decrease to one or grow arbitrarily.
Degree three rules out a universal row. Section~\ref{sec:even-middle-audit}
gives 99 pairs of seeds with this property, including these two.
\end{proof}

\begin{theorem}[Exact counts through order 37]\label{thm:even-middle-finite}
Suppose all five leg lengths of $F$ are positive and even, and its order is at most 37. Then
\[
 \tau(F)=
 \begin{cases}
 3,&r=s=u=v=2,\quad \ell\in\{12,18\},\\
 2,&\text{otherwise}.
 \end{cases}
\]
\end{theorem}
\begin{proof}
For an odd prime $p$ and a row whose differences are powers of $p$, including $1$, mark the offset residue modulo $p$ of each nonunit edge. A start fails precisely when its negative is marked. A collection for one prime covers every start exactly when the marked sets have empty intersection. The certificates of Section~\ref{sec:even-middle-audit} supply such covers, using three rows modulo 3 in the two exceptional cases. The degree argument above excludes one row.

For the lower bound in the two exceptional cases, suppose two rows suffice. Each has a nonunit edge. If a prime dividing a difference in one row differs from a prime dividing a difference in the other, the Chinese remainder theorem gives a positive start invalidating both. Thus all differences in both rows are powers of one common prime $p$. If $p=2$, each row must cover an entire starting parity, since its nonunit edges exclude a parity and the row must work somewhere. In particular one row covers even starts. The $(n+1)/2$ even labels would occupy independent positions of degree at most two, since all incident differences must be one. Deleting the three branches leaves five even paths with combined independence number $(n-3)/2$. This rules out $p=2$.

For odd $p<n$, the exhaustive host test in Section~\ref{sec:even-middle-audit} shows that every two feasible marked sets intersect, completing the lower bound.
\end{proof}

\subsection{A sharp three-template bound with two varying legs}\label{sec:three-variable}

\begin{theorem}[Three exterior legs of length two]\label{thm:three-variable}
For all positive integers $x,k$,
\[
 2\le\tau(F(x,2,2,2;2k))\le3.
\]
The upper bound can be attained using only edge differences in $\{1,2,3,4,6,8,9\}$. The constant three is best possible.
\end{theorem}
\begin{proof}
Put $L=2k$, $n=x+9+L$ and let $s$ be the start. Two rows, one for each parity, will handle $s+n\not\equiv0\pmod3$. A third row will cover all $s+n\equiv0\pmod3$ regardless of parity. For an edge of difference $d$ we need only test primes dividing $d$.

\paragraph{Extending the first leg.}
A row constructed at first length $b$ with first-leg tip 0 can be used for every $x\ge b-1$ with $x\ge1$. For $x=b-1$ delete that tip. For $x\ge b$ append $-1,-2,\ldots,-(x-b)$, with the list empty at equality. Translate the surviving offsets by $x-b$. The operation preserves the interval, adds only unit edges and translates the order and all old offsets by the same amount. In particular, a condition on $s+n$ is unchanged when the start on the old offsets is taken as $s+x-b$.

\paragraph{The two parity rows.}
First set $b=2$, $t=s+x-2$ and $m=(11+L)\bmod3$, so $t+m\equiv s+n\pmod3$. The column $P$ gives the first leg and $Q,R,S$ the remaining exterior legs. The last column gives the initial middle path. Complete it consecutively from 11 up to $10+L$, then extend the first leg as above.
\[
\begin{array}{cc|c|cccc|c}
 t&m&(O,X,Y)&P&Q&R&S&\text{Middle}\\\hline
 \text{odd}&0&(10,2,9)&1,0&3,4&6,5&8,7&11\\
 \text{odd}&1&(10,2,7)&1,0&3,4&6,5&8,9&11\\
 \text{odd}&2&(8,2,5)&1,0&10,9&4,3&6,7&11\\
 \text{even}&1&(7,10,4)&1,0&9,8&3,2&5,6&11\\
 \text{even}&2&(5,2,8)&1,0&3,4&7,6&9,10&11
\end{array}
\]
In each row every even difference joins odd labels at the indicated parity of $t$. Every difference divisible by 3 has both offsets congruent to $m$ modulo 3 before translation. Thus the rows work whenever $s+n\not\equiv0\pmod3$.

\paragraph{The missing even row.}
If $m=0$ then $L\equiv1\pmod3$, so $L\ge4$. For even $t$ use the following table. Take $b=x$ for $x\le3$ and $b=5$ for $x\ge4$. Complete the middle leg consecutively from its displayed tip to $b+8+L$. Only the last row needs the first-leg operation.
\[
\begin{array}{c|c|c|ccc|c}
 b&(O,X,Y)&P&Q&R&S&\text{Middle}\\\hline
 1&(2,0,5)&1&4,3&6,7&8,9&10\\
 2&(3,0,6)&1,2&9,10&5,4&7,8&11\\
 3&(4,0,7)&1,2,3&8,9&6,5&10,11&12\\
 5&(6,15,3)&12,11,10,9,0&14,13&2,1&4,5&7,8,16
\end{array}
\]
The effective start $s+x-b=t+2-b$ has parity $b\bmod2$. At this parity every even difference joins odd labels. For $b=1,2,3,5$ the offsets on edges of difference divisible by 3 lie respectively in classes $2,0,1,0$, which equal $b+9+L\bmod3$. This proves the required coverage for both parities.

\paragraph{A row for the remaining class.}
Again take $b=2$. Choose $r\in\{2,4,6,8,10,12\}$ with $L\equiv r\pmod{12}$. Start with the following row at middle length $r$.
\begin{center}
\small
\setlength{\tabcolsep}{3pt}
\begin{tabular}{c|c|cccc|l}
$r$&$(O,X,Y)$&$P$&$Q$&$R$&$S$&Middle\\\hline
2&3,2,6&1,0&5,4&7,8&9,10&12,11\\
4&5,2,8&1,0&3,4&7,6&11,12&14,13,10,9\\
6&7,10,4&1,0&9,8&3,2&5,6&16,15,14,13,12,11\\
8&3,2,6&1,0&5,4&7,8&15,16&12,11,10,9,18,17,14,13\\
10&5,2,8&1,0&3,4&9,10&17,18&6,7,16,15,14,13,12,11,20,19\\
12&7,4,10&1,0&3,2&9,8&11,12&16,17,18,19,20,21,22,13,14,15,6,5
\end{tabular}
\end{center}
Let $h=10+r$ be the current maximum. Each row is a permutation of $0,\ldots,h$. Its differences are $1,3,9$, and every nonunit edge lies in one of the two offset classes $h-1,h$ modulo 3. Moreover $h-1$ and $h$ are consecutive vertices on the middle leg.

Replace that edge, in the direction from $h-1$ to $h$, by the following path with $h$ added to each entry, reversing the list if necessary:
\[
 -1,\ 8,\ 7,\ 6,\ 9,\ 10,\ 11,\ 12,\ 3,\ 4,\ 5,\ 2,\ 1,\ 0.
\]
The internal entries use $1,\ldots,12$ exactly once. The four nonunit steps are $-1$ to 8, 6 to 9, 12 to 3 and 5 to 2. Their endpoint classes are $-1$ or 0 modulo 3 before adding $h$. The new maximum is $h+12$ and its predecessor is adjacent to it. Thus the operation repeats $(L-r)/12$ times with the same two classes. After the first-leg operation, all nonunit edges lie in offset classes $n-2,n-1$ modulo 3. If $s+n\equiv0\pmod3$ neither class receives a multiple of 3.

For a fixed tree the parity table contributes just two permutations and the last table one. The lower bound follows from the degree-three vertices. The two order-23 and order-29 exceptions in Theorem~\ref{thm:even-middle-finite} establish sharpness.
\end{proof}

\paragraph{A second variable exterior leg.}\label{sec:two-fixed-legs}
\begin{theorem}[Two fixed exterior legs of length two]\label{thm:two-fixed-legs}
For all positive integers $a,b,k$,
\[
\begin{aligned}
2&\le\tau\bigl(T(1,1;2a,2b,2,2;2k)\bigr)\le3,\\
2&\le\tau\bigl(T(1,1;2a,2,2b,2;2k)\bigr)\le3.
\end{aligned}
\]
Both families are uniformly prime. The upper bound is sharp for each family.
\end{theorem}
\begin{proof}
A single template cannot cover all starts at a vertex of degree three. If $k=1$, Theorem~\ref{thm:even-middle-free} gives equality at the lower bound. If $\min(a,b)=1$, apply Theorem~\ref{thm:three-variable}. For the remaining parameters Section~\ref{sec:two-fixed-audit} supplies three templates by a computer-assisted construction. Its main step extends two paths simultaneously by 20 and 2 edges. For a sufficiently long middle leg we exchange the roles of those paths and allow repeatable detours on the middle leg. No restriction on the relative lengths remains. At $a=b=1$ and $k=6,9$ the value is three by Theorem~\ref{thm:even-middle-finite}.
\end{proof}

\subsection{Three exterior legs of length four and one of length two}
\begin{theorem}\label{thm:4442-middle}
Write $H_\ell=T(1,1;4,4,4,2;\ell)$. For every positive even $\ell$,
\[
 2\le\tau(H_\ell)\le3,\qquad
 \tau(H_{22+26j})=2\quad(j\ge0).
\]
For every positive odd $\ell$ we have $\tau(H_\ell)=4$.
\end{theorem}
\begin{proof}
The odd case follows from Theorem~\ref{thm:adj-four}. The degree-three vertices exclude one template, since a universal row can have only unit differences. Order the offsets by $O,X,Y$, then by the four exterior legs in the indicated order, then by the middle leg, always going outwards. The spine is $X,O,Y$. The maximum offset is $16+\ell$.

We use the following insertion on the middle leg, a reflected form of the detours in Section~\ref{sec:two-fixed-audit}. Write $[a,b]_*$ for the consecutive list from $a$ to $b$ in either direction. Replace the edge $1,0$ (reversing the list if necessary) by one of
\[
\begin{array}{ll}
 D_0(p)&1,[1-p,-1]_*,[-1-p,-2p]_*,-p,0,\\
 D_1(p)&1,1-p,1-2p,-2p,[-p,2-2p]_*,[2-p,0]_* .
\end{array}
\]
For $p=5,11,13$ the internal entries are precisely $-2p,\ldots,-1$. Add $2p$ to every offset. The length increases by $2p$, and the consecutive pair $1,0$ reappears in either order on this leg. Old differences are unchanged apart from the deleted unit edge. New differences are $1,p$, with the nonunit edges marking endpoint classes $\{0,1,-1\}$ for $D_0$ and $\{0,1,2\}$ for $D_1$ modulo $p$. Thus the same classes suffice after any number of insertions.

For $\ell=22$ take the row
\[
\begin{array}{l}
9,22,8\mid23,24,25,26\mid35,36,37,38\mid7,6,5,4\mid21,34\mid{}\\
10,11,12,13,0,1,14,27,28,29,30,31,32,33,20,19,18,17,16,15,2,3 .
\end{array}
\]
Its differences are 1 and 13. The marked classes modulo 13 are
$B=\{0,1,2,7,8,9\}$. Perform $j$ insertions $D_1(13)$, which add no new classes. Reflect the resulting row by replacing each offset $u$ by $38+26j-u$. The reflected marks are $12-B=\{3,4,5,10,11,12\}$ modulo 13. These sets are disjoint, so the negative of any start avoids at least one of them. This proves the equality.

For the general even case write $\ell=b+10j$ with $b\in\{2,4,6,8,10\}$ and $j\ge0$. The first row is $A_b$ below with $j$ insertions $D_d(5)$. For the other two rows start with the specified seeds $B_i,C_i$. If a seed has middle length $h$, append $-1,-2,\ldots,-(\ell-h)$ to its final zero (nothing if $\ell=h$) and add $\ell-h$ to every entry. A prime on a seed name means to reflect all offsets about the midpoint of the full interval \emph{after} extending. For example, the prime on $B_3$ at $b=10$ uses $h=6$. The last three columns give sets of good starting residues modulo 10 for the respective rows, with digits denoting individual residues.
\[
\begin{array}{c|c|cc|ccc}
 b&d&B&C&A_b&B&C\\\hline
2&0&B_1&C_1'&38&1579&0246\\
4&1&B_1&C_2'&16&3579&0248\\
6&0&B_2&C_1'&38&1579&0246\\
8&1&B_2&C_2'&16&3579&0248\\
10&0&B_3'&C_2&38&1579&0246
\end{array}
\]
{\footnotesize\[\begin{array}{c|l}
A_{2}&5,6,4\mid 7,8,13,12\mid 11,16,17,18\mid 9,10,15,14\mid 3,2\mid 0,1\\
A_{4}&7,12,8\mid 13,14,15,16\mid 17,18,19,20\mid 9,10,11,6\mid 3,4\mid 2,1,0,5\\
A_{6}&9,8,14\mid 7,6,11,12\mid 13,18,17,16\mid 19,20,21,22\mid 15,10\mid 4,5,0,1,2,3\\
A_{8}&7,12,8\mid 13,18,19,20\mid 17,22,23,24\mid 9,10,15,14\mid 3,4\mid 2,1,0,5,6,11,16,21\\
A_{10}&1,6,26\mid 7,8,3,2\mid 11,12,13,14\mid 21,22,23,24\mid 25,20\mid 0,5,4,9,10,15,16,17,18,19\\
B_1&2,7,12\mid 6,5,4,3\mid 8,9,10,11\mid 13,14,18,17\mid 16,15\mid 1,0\\
B_2&2,3,18\mid 4,5,6,7\mid 8,9,10,11\mid 13,12,14,15\mid 16,17\mid 1,0\\
B_3&10,15,20\mid 14,13,12,11\mid 16,17,18,19\mid 4,3,2,1\mid 21,22\mid 9,8,7,6,5,0\\
C_1&11,6,16\mid 5,4,3,2\mid 7,8,9,10\mid 15,14,13,12\mid 17,18\mid 1,0\\
C_2&9,14,4\mid 13,12,11,10\mid 15,16,17,18\mid 5,6,7,8\mid 3,2\mid 1,0\\
\end{array}\]}
To check the table, each seed permutes the offsets from zero to its maximum. For $j=0$ inspect the two spine edges, the first edge of each leg and consecutive pairs within each leg. All differences have prime factors only in $\{2,5\}$. For each such factor $q$ of a difference incident with offset $u$, discard starts congruent to $-u$ modulo $q$. The displayed classes survive. In $A_b$ the added marks also avoid their negatives, since the indicated starts reduce to 3 modulo 5 for $d=0$ and to 1 for $d=1$. In the other rows increasing $j$ translates old offsets by 10 or leaves them unchanged after reflection, and all appended edges are unit steps. Thus every listed class remains good, and each line covers all ten classes.
\end{proof}

\subsection{Joining tips and cutting a common path}
Suppose two pendant paths at distinct vertices have lengths \(b,m\)
and their tips receive consecutive offsets in every row of a cover.
Joining the tips adds a unit edge, preserving every valid start.
The new path has \(L=b+m\) internal vertices. Deleting its edge
after \(b'\) internal vertices gives any positive split
\((b',L-b')\) with the same permutations. The following converse
also applies to overlapping deletion sets.

\begin{theorem}[Common covers and edge transversals]\label{thm:common-cuts}
Let \(D_1,\ldots,D_t\subseteq E(H)\). Suppose no set of at most \(r\)
edges meets every \(D_i\). Then \(r\) fixed offset permutations cover
\(H\) if and only if they cover each \(H-D_i\).
In particular, pairwise disjoint deletion sets suffice when \(t>r\).
\end{theorem}
\begin{proof}
Restriction gives necessity. If all rows fail on \(H\) at one
start, choose a failing edge in each row. Some \(D_i\) misses
all chosen edges, so all rows still fail on \(H-D_i\) at that start.
\end{proof}

The bound is sharp even for paths. On the path with vertices
\(0,\ldots,r+1\) in order, take the \(r\) singleton deletions
of \((i-1,i)\), \(2\le i\le r+1\). In row \(i\) reverse the first
\(i\) offsets of the identity ordering. Its only nonunit step
is from 0 to \(i\), so that row works at every start after its
designated deletion. All rows fail on the full path at start
\((r+1)!\). In the joined path above, any \(r+1\) distinct cuts
therefore suffice to certify a common cover when the permutations
are fixed across the cuts.

\begin{theorem}[Two templates with variable lengths and splits]\label{thm:tip-redistribution}
Each tree in the table has template complexity two for all integers
\(x,y\) at least the indicated minima. The five entries are the
four exterior lengths and the middle length of \(F\).
In a row with index \(i\), the \(i\)-th exterior leg and the
middle leg may be replaced by \emph{any} positive split of their
sum. The same pair covers the joined graph and every split.
\[
\begin{array}{c|l|cc|cc|cc}
 & (r,s,u,v;\ell)&\min x&\min y&x_0&y_0&p&i\\\hline
 A&(x,6,y,2;4)&2&1&4&2&7&4\\
 B&(x,10,y,2;4)&1&5&2&6&7&-\\
 C&(x,4,y,2;10)&3&4&4&6&7&-\\
 D&(x,8,y,2;10)&4&1&6&2&11&4\\
 E&(x,y,2,4;10)&1&3&2&4&7&3\\
 F&(x,6,y,2;12)&7&3&8&4&11&2\\
 G&(x,y,2,6;12)&4&5&6&6&13&4\\
 H&(x,6,y,2;14)&3&3&4&4&13&4\\
 I&(x,6,y,2;8)&2&1&4&2&7&-\\
 J&(x,6,y,2;16)&3&5&4&6&7&-\\
 K&(6,6,6,2;16)&-&-&-&-&11&2\\
 L&(x,6,y,2;16)&7&7&8&8&13&2
\end{array}
\]
\end{theorem}
\begin{proof}
At \((x_0,y_0)\), or at the fixed lengths in K, use the following
rows in the order of Section~\ref{sec:even-middle}. The last
column lists endpoint residues on jumps of size \(p\).
Here \([a,b]_*\) denotes the inclusive consecutive list in either direction.
{\scriptsize\setlength{\arraycolsep}{2pt}\par\noindent\resizebox{\linewidth}{!}{$
\begin{array}{c|l|l}
A_1&5,6,12\mid 7,8,1,0\mid [13,18]_*\mid 19,20\mid 11,10\mid 4,3,2,9&1,2,5,6\\
A_2&11,4,18\mid 3,2,1,0\mid [5,10]_*\mid 19,20\mid 17,16\mid 12,13,14,15&4\\\hline
B_1&13,6,14\mid 7,0\mid [5,1]_*,[8,12]_*\mid [21,26]_*\mid 15,16\mid 20,19,18,17&0,1,6\\
B_2&9,2,16\mid 1,0\mid 3,4,11,18,[25,20]_*\mid 15,14,13,12,19,26\mid 17,10\mid 8,7,6,5&2,3,4,5\\\hline
C_1&9,2,16\mid 1,8,7,0\mid 3,4,5,6\mid [23,28]_*\mid 15,22\mid [10,14]_*,[21,17]_*&0,1,2\\
C_2&17,10,24\mid 3,2,1,0\mid 9,8,7,6\mid 23,22,21,20,27,28\mid 25,26\mid [16,12]_*,5,4,11,18,19&3,4,5,6\\\hline
D_1&17,6,28\mid [5,0]_*\mid [7,14]_*\mid 29,30\mid 27,16\mid [18,26]_*,15&4,5,6\\
D_2&19,20,18\mid 9,10,11,12,1,0\mid [21,28]_*\mid 29,30\mid 17,16\mid [8,2]_*,13,14,15&1,2,7,8,9\\
\end{array}$}\par}
{\scriptsize\setlength{\arraycolsep}{2pt}\par\noindent\resizebox{\linewidth}{!}{$
\begin{array}{c|l|l}
E_1&9,2,16\mid 1,0\mid 3,10,17,24\mid 23,22\mid 15,14,13,12\mid [8,4]_*,11,18,19,20,21&2,3,4\\
E_2&15,14,8\mid 7,0\mid 21,22,23,24\mid 1,2\mid 9,10,11,12\mid [16,20]_*,13,6,5,4,3&0,1,6\\\hline
F_1&19,18,20\mid [7,0]_*\mid [17,12]_*\mid 31,32,33,34\mid 9,8\mid [30,21]_*,10,11&7,8,9,10\\
F_2&3,4,2\mid [5,11]_*,0\mid [15,20]_*\mid 1,12,23,34\mid 13,24\mid 14,[25,33]_*,22,21&[0,4]_*\\\hline
G_1&19,6,32\mid [5,0]_*\mid 7,8,9,22,21,34\mid 33,20\mid [31,26]_*\mid [18,10]_*,23,24,25&[6,10]_*\\
G_2&17,16,4\mid 15,28,27,14,1,0\mid [29,34]_*\mid 3,2\mid [5,10]_*\mid [18,26]_*,13,12,11&[0,4]_*\\\hline
H_1&17,4,30\mid 3,2,1,0\mid 5,6,7,8,21,20\mid 31,18,19,32\mid 29,28\mid [16,9]_*,[22,27]_*&4,5,6,8,9\\
H_2&3,2,16\mid 1,14,13,0\mid 15,28,27,26,25,12\mid 29,30,31,32\mid 17,18\mid [4,11]_*,[24,19]_*&0,1,2,3,11,12\\
\end{array}$}\par}
{\scriptsize\setlength{\arraycolsep}{2pt}\par\noindent\resizebox{\linewidth}{!}{$
\begin{array}{c|l|l}
I_1&11,4,18\mid 3,2,1,0\mid [5,10]_*\mid 17,24\mid 19,20\mid [12,16]_*,23,22,21&2,3,4\\
I_2&15,14,22\mid 7,8,1,0\mid 13,[6,2]_*\mid 23,24\mid 21,20\mid 16,17,18,19,12,11,10,9&0,1,5,6\\\hline
J_1&17,10,24\mid 3,2,1,0\mid [9,4]_*\mid [31,36]_*\mid 25,26\mid [16,11]_*,[18,23]_*,30,29,28,27&2,3,4\\
J_2&27,20,34\mid 21,14,7,0\mid 13,[6,2]_*\mid [33,29]_*,36\mid 35,28\mid [26,22]_*,[15,19]_*,[12,8]_*,1&0,1,5,6\\\hline
K_1&3,14,2\mid [15,20]_*\mid [25,30]_*\mid 13,24,35,36,37,38\mid 1,0\mid [4,12]_*,23,34,33,22,21,32,31&0,1,2,3,10\\
K_2&7,6,8\mid [5,0]_*\mid 17,16,15,26,25,24\mid [9,14]_*\mid 19,30\mid 18,29,28,27,[38,31]_*,20,21,22,23&[4,9]_*\\\hline
L_1&21,20,22\mid [7,0]_*\mid [19,14]_*\mid [35,42]_*\mid 9,8\mid [34,23]_*,10,11,12,13&7,8,9,10\\
L_2&5,6,4\mid [7,13]_*,0\mid [19,24]_*\mid 3,2,1,14,15,16,29,42\mid 17,30\mid 18,[31,41]_*,28,27,26,25&[0,6]_*\\
\end{array}$}\par}

Each row permutes the full offset interval with differences \(1,p\).
The two residue lists for each letter are disjoint, so at every
start at least one row avoids its negative. In the indexed cases
the two designated tips differ by one in each row. Join them
before varying the other lengths.

Except in K the \(x,y\) tips are the minimum and maximum.
Both rows end the first leg in \(1,0\) in A, D, G and I, and both
end the \(y\)-leg in the two largest offsets in increasing order
in C. Thus the terminal operation permits all indicated decreases
and arbitrary increases. The joins survive these changes. Cutting
as above proves the assertions, and degree three gives the lower
bound. In K the cuts with middle lengths 8 and 16 include the
two order-39 trees \(F(6,14,6,2;8)\) and \(F(6,6,6,2;16)\).
\end{proof}

\begin{corollary}[Two unrestricted exterior lengths]\label{cor:unrestricted-joined}
For every \(x,y\ge1\) and every positive split of \(L\), the following
families have complexity two, with a common pair for all splits
and their joined graph:
\[
\begin{array}{c|c}
 \text{Tree}&\text{Parameters}\\\hline
 F(x,y,L-m,14;m)&L=8\\
 F(x,L-m,y,b;m)&(L,b)\in\{(6,12),(16,14),(18,12),(28,2)\}
\end{array}
\qquad 1\le m<L.
\]
\end{corollary}
\begin{proof}
In \texttt{anc/even\_middle/terminal.json} use the same-branch
record \((b,d,\ell)=(2,14,6)\), joining leg three to the middle.
For the second family use opposite-branch records
\[
 (b,d,\ell)=(4,12,2),\ (14,14,2),\ (12,12,6),\ (2,10,18)
\]
in order, joining legs \(2,4,4,4\), respectively, to the middle.
In each pair the joined tips differ by one in both rows, as checked
in \texttt{anc/joined/splits.py}. The free tips occupy opposite
extremes. Vary them from length two as above, exchanging the outer
branches when the fourth leg was joined. Degree three gives equality.
\end{proof}

\subsection{Periodic growth of a joined path and an exterior leg}
\begin{theorem}\label{thm:joined-periodic}
Let $L=\ell+20j$ with $j\ge0$ integral and $\ell$ from the table. For integers $x\ge X_\ell+2j$, $y\ge Y_\ell$, and $1\le m<L$,
\[
 \tau\bigl(T(1,1;x,L-m,y,2;m)\bigr)\le3.
\]
The three rows can be chosen on the same joined graph for every cut at fixed $x,y,L$.
\[
\begin{array}{c|rrrrrrrrrr}
\ell&8&10&12&14&16&18&20&22&24&26\\\hline
X_\ell&19&19&11&9&15&7&7&5&5&5\\
Y_\ell&9&6&1&9&7&5&9&7&6&6
\end{array}
\]
\end{theorem}
\begin{proof}
Use the spine $X,O,Y$ and attach paths of lengths $x$ at $X$ and $y,2$ at $Y$. Add a second path from $X$ to $O$ with $L$ internal vertices. Number the vertices in the order $O,X,Y$, the three pendant paths outwards, then the internal vertices of this last path from $X$ towards $O$. Cutting the latter path after $L-m$ internal vertices gives the desired tree.

Each seed row uses lengths $u,v,\ell$ in place of $x,y,L$. Write $z=4+u+v+\ell$ for its maximum offset. The $u$-tip is at $z$, the $v$-tip at zero, and the added path contains an internal edge with offsets $z-2,z-1$. In the following operation use coordinates relative to the current maximum. Extend the first tip by $11,22$ and replace the indicated edge by the list
\[
 -2,9,8,7,6,5,4,3,2,1,12,13,14,15,16,17,18,19,20,21,10,-1
\]
in the required orientation. The new entries partition $1,\ldots,22$. The first tip is again maximal and the edge $20,21$ supplies the next insertion site. Thus $j$ repetitions add $2j$ edges to the first leg and $20j$ internal vertices to the joined path. All new differences are 1 or 11. The marked classes from the operation are $z+\{-2,-1,0,1\}$ modulo 11, unchanged by further repetitions.

Change the first length by \(x-u-2j\) and the other by \(y-v\).
The first increment is at least \(-1\), so the maximal tip
can be deleted if needed. In the second leg let \(c(w)\) count
the consecutive offsets \(0,1,\ldots\) read inwards from its tip,
stopping at the end of the leg. These offsets survive every
insertion. The table uses
\[
 X_\ell=\max_w(u-1),\qquad
 Y_\ell=\max\{1,\max_w(v-c(w))\}.
\]
Thus both changes are allowed. Normalize by adding \(y-v\).
For a seed \(w\) let \(B(w)\) be its endpoint residues modulo 11
on jumps of size 11, including any joining edge. The final marks
are contained in \(y+M(w)\), where
\[
 M(w)=\bigl(B(w)\cup(z+\{-2,-1,0,1\})\bigr)-v .
\]
The subtraction is essential because the three seeds may use different $v$.

The file \texttt{anc/joined/atlas.json} gives three records
\((u,v,w)\) per \(\ell\). The checker \texttt{anc/joined/verify.py}
verifies their permutations, differences, insertion sites, terminal
runs and the two maxima in the table. For each \(\ell\) the three
sets \(M(w)\) have empty intersection. Thus one row avoids
\(-s-y\) in its normalized set for every start \(s\), and works
on the entire joined graph.
\end{proof}

\subsection{Middle extensions and an obstruction at the extremes}
\begin{theorem}\label{thm:fixed-middle-446}
For every positive even \(m\),
\[
 2\le\tau\bigl(T(1,1;4,4,6,2;m)\bigr)\le3,
\]
with equality at the lower bound for \(m\le18\).
\end{theorem}
\begin{proof}
The order is \(19+m\), so Theorem~\ref{thm:even-middle-finite}
settles \(m\le18\). Degree three excludes a universal row.
For larger \(m\) write \(m=\ell+22j\) with
\(\ell\in\{12,14,\ldots,32\}\) and \(j\ge0\).
List the offsets at \(O,X,Y\) on the spine \(X,O,Y\), then along
the four exterior legs and the middle leg, all read outwards.
Reflection means replacing \(u\) by \(18+m-u\) in the finished row.
The records in \texttt{anc/fixed\_middle/sel.json} are
\[
 [4,[(\ell,d,f,w),(h_1,f_1,w_1),(h_2,f_2,w_2)]].
\]
In \(w\) apply \(j\) insertions \(D_d(11)\) of
Theorem~\ref{thm:4442-middle} on the middle edge with offsets
\(1,0\) in either order, possibly at the attachment. Reflect if
\(f=1\). Each \(w_i\) has middle length \(h_i\le\ell\) and middle
tip zero. Append \(m-h_i\) consecutive offsets below zero there,
translate by \(m-h_i\) and reflect if \(f_i=1\).

For each of the eleven records \texttt{anc/fixed\_middle/verify.py}
checks the lengths, permutations and required positions. For
\(j=0,1\) the only primes dividing edge differences are 2 and 11,
and for each start modulo 22 at least one row passes every edge.
The first row serves both parities, the second only odd starts
and the third only even starts. Further insertions restore the
same edge residues up to reversal, deleting a unit edge, and all
old offsets remain fixed modulo 22. The terminal extensions add
only unit edges. Thus the second check suffices for all \(j\ge1\).
\end{proof}

\begin{proposition}[Extreme offsets]\label{prop:extreme-offsets-cover}
Let \(p\) be prime and \(n\equiv1\pmod p\). In any cover of an
\(n\)-vertex graph in which every edge difference is either one
or divisible by \(p\), some row assigns both extreme offsets to
vertices of degree at most one.
\end{proposition}
\begin{proof}
Choose a row valid at start \(p\). The labels at offsets \(0,n-1\)
are multiples of \(p\), so every incident edge must have difference
one. Each extreme has at most one such neighbour.
\end{proof}
For the preceding tree, \(m\equiv4\pmod{22}\) gives \(11\mid18+m\).
A construction using only powers of 11 therefore fails if every
row places at least one extreme at an internal vertex.

\subsection{One residue rule for four exterior configurations}
\begin{theorem}\label{thm:common-rule-18}
Let $(a,b,c)$ be one of $(4,4,8),(4,8,4),(6,6,4),(4,6,6)$. For every $k\ge1$,
\[
 2\le \tau\bigl(T(1,1;a,b,c,2;2k)\bigr)\le3.
\]
Equality holds at the lower bound for $1\le k\le8$. For $k\ge9$ all four families admit the same rule for selecting a row from the start and the order.
\end{theorem}
\begin{proof}
Put $m=2k$ and $z=m+20$, so the offset interval is $[0,z]$. For $m\le16$ apply Theorem~\ref{thm:even-middle-finite}. A degree-three vertex excludes a single row. In the remaining cases write $m=\ell+22j$ with $\ell\in\{18,20,\ldots,38\}$ and $j\ge0$.

For a row let its marks modulo $p$ be the residues $u-z$ for offsets $u$ on edges whose difference is divisible by $p$. Use the partition modulo 11
\[
 A=\{0,1,2,6,8,9,10\},\qquad B=\{3,4,5,7\}.
\]
We construct three rows $R_0,R_1,R_2$. Row $R_0$ uses differences 1 and 11 and has all its marks modulo 11 in $A$. Rows $R_1,R_2$ use differences with prime factors only in $\{2,11\}$, and have all their marks modulo 11 in $B$. On edges of even difference, both offsets are even in $R_1$ and odd in $R_2$. Thus for a start $s$ use
\[
 \begin{cases}
 R_0,&-s-z\bmod 11\in B,\\
 R_1,&-s-z\bmod 11\in A,\ s\text{ odd},\\
 R_2,&-s-z\bmod 11\in A,\ s\text{ even}.
 \end{cases}
\]
Indeed, a common prime divisor must divide the difference, and would force the mark $-s-z$ for that prime. The selection excludes 11, while the parity conditions exclude 2.

The finite data in \texttt{anc/common\_rule/rows.json} consist of records $((a,b,c),T,W)$ indexed by the ordered triple of exterior lengths. Offsets are listed first at $O,X,Y$ on the spine $X,O,Y$, then along the five legs in order, going outwards. For each record $T$ gives two permutations for middle length 12, both ending that leg at zero. Use them for $R_1,R_2$, respectively. Append $-1,\ldots,-(m-12)$ on that leg and add $m-12$ throughout. Only unit edges are added. Both the maximum and every old offset increase equally, and the increment is even.

The eleven entries of $W$ are indexed by increasing $\ell$. Each is a permutation with the offsets $1,0$ adjacent in either order on the middle leg, possibly at the attachment. Apply $j$ insertions $D_0(11)$ as in Theorem~\ref{thm:fixed-middle-446}, then reflect about the midpoint of $[0,z]$ to obtain $R_0$. After reflection an offset $u$ of the unreflected row contributes relative residue $-u$. Each insertion shifts the old offsets by 22, restores the adjacent extreme pair and adds only differences 1 and 11. Its new nonunit edges have unreflected endpoint residues $0,1,-1$ modulo 11. Their negatives belong to $A$.

The finite checks, reproduced in \texttt{anc/common\_rule/verify.py}, are to check each of the 52 permutations and the stated tip or adjacency condition, inspect every edge difference and test the mark and parity conditions above, reflecting each entry of $W$ for the mark test. All checks pass. The preservation arguments give the result for every $j$.
\end{proof}

\subsection{One construction for three fixed exterior pairs}
\begin{theorem}\label{thm:variable-six-unified}
For \(a\in\{4,6,8\}\) and all positive even \(d,m\),
\[
 2\le\tau\bigl(T(1,1;a,6,d,2;m)\bigr)\le3.
\]
More generally, for arbitrary integers \(a,d\ge4\) the value is
two at \(m=2\) and at most three at \(m=6\).
\end{theorem}
\begin{proof}
Degree three gives the lower bound. Put \(z=a+10+d+m\).
Use the sets \(A,B\) of Theorem~\ref{thm:common-rule-18}, now
marking an edge of difference divisible by 11 at \(u-z-t\bmod11\)
for either endpoint \(u\) and a common shift \(t\). Row \(R_0\)
has differences 1 or 11 and marks in \(A\). Rows \(R_1,R_2\)
have differences supported on \(\{2,11\}\) and marks in \(B\).
Even differences have even endpoints in \(R_1\) and odd endpoints
in \(R_2\). Hence use \(R_0\) if \(-s-z-t\bmod11\in B\), and
otherwise \(R_1\) for odd \(s\) and \(R_2\) for even \(s\).

\paragraph{Reduction to finite rectangles.}
For each \(a\) begin with the eleven even lengths from \(d_*\)
to \(d_*+20\) and the eleven from \(m_*\) to \(m_*+20\).
The last three columns count the available seeds by row.
\[
\begin{array}{c|cc|c|rrr}
a&d_*&m_*&\text{base pairs}&R_0&R_1&R_2\\\hline
4&4&12&122&19&7&7\\
6&6&10&122&16&9&6\\
8&4&10&121&16&8&10
\end{array}
\]
For \(a=4,6\) replace \((d_*,12)\) in the product by
\((d_*+22,12)\) and \((d_*,34)\). The omitted trees have orders
31 and 35, so Theorem~\ref{thm:even-middle-finite} applies.
Every other target above the two thresholds comes from a listed
pair by independent increments of 22. Indeed in the exceptional
residue class at least one coordinate has increased by 22 or more.

\paragraph{Reusing rows.}
For each base pair \((d,m)\) select the three seeds independently.
The files \texttt{4.json}, \texttt{6.json}, \texttt{8.json} in
\texttt{anc/variable\_six} give three lists of records
\((x,y,f,h,w)\) in row order. The permutation \(w\) has legs
\(a,6,x,2,y\) in the order of Theorem~\ref{thm:fixed-middle-446}.
Require \(x\le d,\ y\le m\).
\begin{itemize}
\item For \(R_0\), require \(22\mid m-y\). The third tip is maximal.
Apply \((m-y)/22\) insertions \(D_h(11)\) on the middle edge
with offsets \(1,0\) in either order. Extend the third leg by
\(d-x\) consecutive offsets above the maximum, then reflect
\(u\mapsto z-u\) if \(f=1\).
\item For \(R_1,R_2\) the third and middle tips occupy opposite
extremes. Extend both consecutively outwards by \(d-x,m-y\)
respectively, then translate the minimum to zero.
\end{itemize}
For each candidate compute the shifts \(t\bmod11\) satisfying the
row conditions above. For \(R_0\) also require
\[
 \begin{cases}
 -q-t\in A & (f=1),\\
 q-z-t\in A & (f=0)
 \end{cases}
 \quad\bmod 11,\qquad
 q\in\begin{cases}
 \{0,1,-1\}&(h=0),\\
 \{0,1,2\}&(h=1).
 \end{cases}
\]
These are the marks of a further insertion, even when the base
row used none. For each row take the union of the admissible
shift sets over its candidates. The intersection of the three
unions is nonempty for all 365 pairs, as verified by
\texttt{anc/variable\_six/verify.py}, which also checks the
permutations, differences, parities and required positions.
Choose a common shift and one witnessing seed per row.

Increasing either target length by 22 preserves the shift:
old offsets and the maximum are unchanged modulo 22, and every
additional edge is a unit edge or belongs to the tested insertion.
The insertion restores its site and leaves the third tip maximal
before reflection. This proves coverage throughout the rectangles.

\paragraph{Short legs.}
For \(m=2,6\) start at \(a=4\). The first two rows use
\((d,m,p)=(6,2,7)\), the last three \((4,6,5)\). The right
column gives ordinary endpoint residues on jumps of size \(p\).
{\scriptsize\[
\begin{array}{l|l}
11,4,18\mid3,2,1,0\mid5,6,7,8,9,10\mid17,16,15,14,21,22\mid19,20\mid12,13&\{0,4\}\\
9,10,16\mid3,2,1,0\mid11,12,13,6,5,4\mid17,18,19,20,21,22\mid15,14\mid8,7&\{2,3,6\}\\ \hline
9,4,14\mid3,2,1,0\mid5,10,15,20,21,22\mid19,18,23,24\mid13,12\mid8,7,6,11,16,17&\{0,1,3,4\}\\
11,10,16\mid5,6,1,0\mid9,8,7,2,3,4\mid21,22,23,24\mid17,18\mid12,13,14,15,20,19&\{0,1,2\}\\
17,12,22\mid7,2,1,0\mid11,10,9,4,5,6\mid21,20,19,24\mid23,18\mid16,15,14,13,8,3&\{2,3,4\}
\end{array}\]}
Each group uses only differences \(1,p\) and has empty total
intersection of marks. The first tip is zero and the third is
maximal. Extend the first leg below zero and the third above the
maximum, translating both groups to minimum zero. For \(m=2\)
one may also shorten the third leg by one or two vertices, since
both rows end that leg with \(21,22\). These operations preserve
coverage by a common translation of surviving marks and prove
the assertions for arbitrary \(a,d\ge4\).

Return to the stated even lengths and \(a\in\{4,6,8\}\).
For \(d=2\) apply Theorem~\ref{thm:two-fixed-legs}, and for
\((a,d)=(6,4)\) apply Theorem~\ref{thm:common-rule-18}.
Cases A and I of Theorem~\ref{thm:tip-redistribution}
cover \(m=4,8\), respectively.
For \(a=4,m=10\), interchange the first two legs and use
case C of Theorem~\ref{thm:tip-redistribution}.
\end{proof}

\begin{corollary}\label{cor:exterior-eighteen}
Let the four exterior lengths of \(T(1,1;r,s,u,v;m)\) be positive
even integers of sum at most 18, with at least one equal to two.
For odd \(m\) the template complexity is four. For positive even
\(m\) it is between two and three, and both bounds occur.
Through order 37 the even case has value two except when all
four exterior lengths are two and \(m\in\{12,18\}\), when it is three.
\end{corollary}
\begin{proof}
Apply Theorems~\ref{thm:adj-four} and~\ref{thm:even-middle-finite}
for the odd and finite assertions. With at least two exterior
lengths equal to two, use Theorem~\ref{thm:two-fixed-legs}.
Otherwise move the unique two to the last position. Up to exchanging
the first two legs the remaining possibilities are
\[
\begin{array}{c|l|l}
r+s+u+v &(r,s,u)&\text{Theorem}\\\hline
14&(4,4,4)&\ref{thm:4442-middle}\\
16&(4,4,6),\ (4,6,4)&\ref{thm:fixed-middle-446},\ \ref{thm:variable-six-unified}\\
18&(4,4,8),\ (4,8,4),\ (6,6,4),\ (4,6,6)&\ref{thm:common-rule-18}
\end{array}
\]
Indeed the three remaining lengths are even, at least four and
sum to at most 16. The table exhausts the choices of the partner
of the length-two leg.
\end{proof}

\subsection{A fixed residue partition for middle lengths \(22+20j\)}
\begin{theorem}\label{thm:all-exterior-progression}
For all integers \(X,D\ge2\) and \(j\ge0\),
\[
 \boxed{\tau\bigl(T(1,1;X+2j,6,D,2;22+20j)\bigr)=2.}
\]
Both rows use only differences 1 and 11. The choice between them
depends only on \(s+D\bmod 11\), where \(s\) is the starting label.
\end{theorem}
\begin{proof}
For an edge of difference 11 mark either endpoint offset \(w\)
by \(w-D\bmod 11\). The edge fails precisely when its mark equals
\(-s-D\bmod 11\). We construct two rows whose marks are respectively
\[
 U=\{0,1,2,3,4\},\qquad V=\{5,6,7,8,9,10\}.
\]

\paragraph{Three seeds at \(D=2\).}
List the central branching vertex first, then its two branching
neighbours in order, followed by the four exterior legs. Each
continuation line gives the middle leg. Read legs outwards and
write \([a,b]_\ast\) for the list from \(a\) to \(b\) by unit steps.
In the auxiliary row \(C\) the empty first leg has its tip at the
first outer branching vertex.
{\scriptsize\[
\begin{array}{c|l}
A&13,24,2\mid 25,36\mid [23,18]_\ast\mid 1,0\mid 3,14\\
&[12,4]_\ast,15,26,27,16,17,[28,35]_\ast\\\hline
B&23,34,22\mid 35,36\mid 33,32,31,20,9,8\mid 11,0\mid 21,10\\
&[24,30]_\ast,19,18,[7,1]_\ast,[12,17]_\ast\\\hline
C&33,44,22\mid \varnothing\mid 43,42,41,52,53,54\mid 11,0\mid 21,10\\
&32,31,20,[9,1]_\ast,[12,19]_\ast,[30,23]_\ast,[34,40]_\ast,[51,45]_\ast
\end{array}
\]}
Each row permutes \(0,\ldots,Z\) with differences 1 and 11.
The third tip is always zero. The table gives the first and middle
lengths, the two corresponding tip offsets relative to \(Z\), and
the marks obtained by subtracting 2 from the endpoints of jumps of
size 11.
\[
\begin{array}{c|cc|r|c|c}
 &\text{first}&\text{middle}&Z&\text{relative tips}&\text{marks}\\\hline
 A&2&22&36&(0,-1)&U\\
 B&2&22&36&(0,-19)&V\\
 C&0&42&54&(-10,-9)&V
\end{array}
\]

\paragraph{Simultaneous extension.}
Relative to the current maximum \(Z\), append the following
positions to the two indicated legs.
\[
\begin{array}{c|c|l|c}
 &\text{first}&\text{middle}&\text{marks introduced}\\\hline
 A&11,22 &[10,1]_\ast,[12,21]_\ast &\{0,1,2\}\\
 C&1,12 &[2,11]_\ast,[22,13]_\ast &\{8,9,10\}
\end{array}
\]
In each row the lists partition \([1,22]\) and restore the relative
tips after \(Z\) increases by 22. The jumps of size 11 have local
endpoint residues \(-1,0,1\) in \(A\) and \(0,1,2\) in \(C\).
Adding \(Z-2\) modulo 11 gives the last column at every repetition.
All other new edges have difference one.

For the first template repeat \(A\) exactly \(j\) times. For the
second use \(B\) unchanged if \(j=0\), and otherwise repeat \(C\)
exactly \(j-1\) times. Both middle lengths are now \(22+20j\).
In \(A\) and \(B\) append \(X-2\) consecutive offsets above the
maximum at the first tip. In \(C\) the first length is \(2j-2\),
so append \(X+2\) such offsets. The jump from relative position
\(-10\) to 1 has mark \(54+1-2\equiv9\pmod{11}\), including when
\(j=1\). All subsequent steps are unit steps. Thus both first
lengths are \(X+2j\).

\paragraph{Arbitrary third length.}
Both third tips remain at zero. Append \(-1,\ldots,-(D-2)\)
there, using the empty list for \(D=2\), and translate each entire
row by \(D-2\). This gives every offset from zero to \(32+X+D+22j\)
once. The added edges have difference one, and
\[
 (w+D-2)-D=w-2
\]
preserves both mark sets. Choose the second template if
\(-s-D\bmod 11\) belongs to \(U\), and the first otherwise.
A single universal template would require only unit differences,
since any prime divisor of a larger difference divides both
endpoint labels for some start. Degree three precludes this.
\end{proof}

\subsection{Two templates for the middle lengths \(24+20j\)}
\begin{theorem}\label{thm:progression24-all}
For all integers \(X,D\ge2\) and \(j\ge0\),
\[
 \boxed{\tau\bigl(T(1,1;X+2j,6,D,2;24+20j)\bigr)=2.}
\]
For \(j\ge5\) a single pair of templates on 149 vertices generates
all these covers by simultaneous insertion and independent exterior
extensions. The only differences required in this range are
\(1,11,121\).
\end{theorem}
\begin{proof}
We first give the coverage criterion, then describe how to grow the
templates. The explicit seed lists follow the proof. Throughout,
\([a,b]_\ast\) lists consecutive integers from \(a\) to \(b\)
in the indicated direction.

\paragraph{Residues and seed selection.}
A pair with parameters \((X_0,d,j_0)\) has leg lengths
\(X_0+2j_0,6,d,2,24+20j_0\) and maximum offset
\(z_0=34+X_0+d+22j_0\). For its prime \(p\) the allowed
differences are \(1,p,p^2\). Record the mark \(w-d\bmod p\)
at either endpoint \(w\) of a nonunit edge. For start \(s\) such
an edge fails precisely when \(p\mid s+w\), since its difference
is a power of \(p\). Thus disjoint mark sets suffice for a cover.

Choose the pair below using the target parameters. A dash allows
every value at least two. Take \(j_0=\min(j,5)\). The last two
columns give the exact seed marks, with inclusive intervals.
{\small\setlength{\arraycolsep}{3pt}\[
\begin{array}{c|ccc|c|c|l|l}
 &j&X&D&(X_0,d)&p&M_1&M_2\\\hline
 A&0&-&2&(2,2)&11&\{0,1,8,9,10\}&[2,7]\\
 B&0&2&\ge3&(2,2)&11&[0,4]&[5,10]\\
 C&0&\ge3&3&(3,3)&13&\{0,1,2,10,11\}&\{3,4,6,7,8,9\}\\
 D&0&3&\ge4&(3,4)&7&[0,2]&[3,6]\\
 E&0&\ge4&\ge4&(4,4)&13&[0,3]\cup\{11,12\}&[4,10]\\\hline
 F&1&-&-&(2,2)&7 &[0,2]&[4,6]\\
 G&2&-&-&(2,2)&7 &[0,2]&[3,6]\\
 H&3&2&-&(2,2)&7 &[0,2]&[3,6]\\
 I&3&\ge3&-&(3,2)&17&[0,4]\cup\{6,7\}&\{8,9\}\cup[12,16]\\
 J&4&-&-&(2,2)&29&\{15,16\}\cup[25,28]&\{0,1,2,13,14\}\\
 K&\ge5&-&-&(2,2)&11&[0,3]&\{4,5,7,8,9,10\}
\end{array}
\]}
Expanding the lists gives permutations of \(0,\ldots,z_0\).
Taking differences on the two central edges and along the five
paths, including their attachment edges, gives the allowed
differences and the mark sets above. In every row used with
\(X>X_0\) the first tip is maximal, and in every row used with
\(D>d\) the third tip is zero.

\paragraph{The common insertion for \(j\ge5\).}
Before the exterior extensions take \(X_0=d=2\) and start at
\(j_0=5\), so \(z_0=148\). Write \(z\) for the current maximum.
Set \(a=z-h\) and \(u=a+t-11\). The initial data and the marks
introduced in each repetition are
\[
\begin{array}{c|cc|cc|l}
 &h&t&a\ (j=5)&u\ (j=5)&\text{new edge marks}\\\hline
 K_1&2&1&146&136&\{0,1,2,3\}\\
 K_2&6&7&142&138&\{4,5,7,8,9\}
\end{array}
\]
Indeed, the first legs end in \([146,148]_\ast\) and
\([142,148]_\ast\), respectively. The middle legs contain
\(136,137\) and \(139,138\), respectively.
Replace the suffix \([a,z]_\ast\) by \(a,a+11,[a+22,z+22]_\ast\).
On the middle edge from \(u\) to \(u+1\) insert
\[
 [t,1]_\ast,\quad [12,21]_\ast,\quad [10,t+1]_\ast
\]
with \(a\) added to each entry and with the order reversed if
the edge is traversed backwards. These twenty offsets fill
\([a+1,a+21]\) except for \(a+11\), used by the first leg.
Together the two replacements
use each offset from \(a\) to \(z+22\) exactly once, leaving
all offsets below \(a\) in place.
The nonunit jumps in the replacement have size 11. Their marks
are \(a-2\) plus \(0,t,1,10,t+1\) modulo 11, giving the stated
subsets of the original mark sets.

The new maximum is \(z+22\). The first suffix now starts at
\(a+22\), and the central run of the insertion contains the edge
\(u+22,u+23\) in one orientation. Both hypotheses are therefore
restored. After \(j-5\) repetitions the first and middle lengths
are \(12+2(j-5)=2+2j\) and \(124+20(j-5)=24+20j\).

\paragraph{Completion.}
Append \(X-X_0\) consecutive offsets above the current maximum
at the first tip. Append \(-1,\ldots,-(D-d)\) at the third tip
and translate the entire row by \(D-d\), omitting any extension
of length zero. All added edges have difference one. The final
maximum is \(34+X+D+22j\), and the final marks normalized by
\(D\) are unchanged because \(w+(D-d)-D=w-d\).

The forbidden mark for start \(s\) is now \(-s-D\bmod p\).
Since the two mark sets remain disjoint, at least one row works.
Conversely, any nonunit difference has a prime divisor and hence
fails for some positive start. A universal row would therefore
need three distinct neighbours at unit distance from one offset,
which is impossible.
\end{proof}

\paragraph{Seed certificates.}
Each row begins with the central branching offset and the two
outer branching offsets in order, followed by the four exterior
legs. Continuation lines give the middle leg. Read all legs outwards.
{\scriptsize\[
\begin{array}{c|l}
A_1&35,36,34\mid 37,38\mid [25,30]_\ast\mid 33,22\mid 23,12\\
&24,13,2,1,0,[11,3]_\ast,[14,21]_\ast,32,31\\\hline
A_2&17,16,18\mid 27,38\mid [5,0]_\ast\mid 19,8\mid 7,6\\
&[28,37]_\ast,[26,20]_\ast,[9,15]_\ast\\\hline
B_1&13,24,2\mid 25,36\mid [23,18]_\ast\mid 1,0\mid 3,14\\
&[12,4]_\ast,15,26,37,38,27,16,17,[28,35]_\ast\\\hline
B_2&21,32,22\mid 31,30\mid [33,38]_\ast\mid 11,0\mid 23,24\\
&10,9,20,19,[8,1]_\ast,[12,18]_\ast,[29,25]_\ast\\\hline
C_1&16,29,3\mid 28,27,40\mid [30,35]_\ast\mid 2,1,0\mid 4,17\\
&[15,5]_\ast,[18,26]_\ast,39,38,37,36\\\hline
C_2&24,25,23\mid 38,39,40\mid [26,31]_\ast\mid 10,9,8\mid 36,37\\
&[11,19]_\ast,32,33,34,35,22,21,20,[7,0]_\ast\\
\end{array}
\]}

{\scriptsize\[
\begin{array}{c|l}
D_1&5,6,4\mid 7,8,9\mid [13,18]_\ast\mid 3,2,1,0\mid 11,10\\
&12,[19,41]_\ast\\\hline
D_2&17,10,16\mid 11,12,13\mid [3,7]_\ast,14\mid 15,8,1,0\mid 9,2\\
&[18,41]_\ast\\\hline
E_1&17,18,4\mid 31,30,29,42\mid 19,[32,36]_\ast\mid 3,2,1,0\mid 5,6\\
&[16,7]_\ast,[20,28]_\ast,[41,37]_\ast\\\hline
E_2&37,38,24\mid 39,40,41,42\mid [25,30]_\ast\mid 11,12,13,0\mid 23,10\\
&36,35,22,[9,1]_\ast,[14,21]_\ast,34,33,32,31\\
\end{array}
\]}

{\scriptsize\[
\begin{array}{c|l}
F_1&51,44,2\mid 45,52,59,60\mid [43,38]_\ast\mid 1,0\mid 3,10\\
&[50,46]_\ast,[53,58]_\ast,[9,4]_\ast,[11,37]_\ast\\\hline
F_2&55,56,48\mid 57,58,59,60\mid [7,2]_\ast\mid 49,0\mid 47,46\\
&[54,50]_\ast,1,[8,45]_\ast\\\hline
G_1&51,58,2\mid 65,66,73,80,81,82\mid [59,64]_\ast\mid 1,0\mid 3,52\\
&[50,25]_\ast,[74,79]_\ast,[72,67]_\ast,[18,24]_\ast,[17,4]_\ast,[53,57]_\ast\\\hline
G_2&63,70,56\mid [77,82]_\ast\mid [69,64]_\ast\mid 49,0\mid 55,54\\
&[62,57]_\ast,[8,13]_\ast,20,21,[28,33]_\ast,[40,35]_\ast,[42,48]_\ast,41,34,27,[76,71]_\ast,\\
&[22,26]_\ast,[19,14]_\ast,[7,1]_\ast,50,51,52,53\\
\end{array}
\]}

{\scriptsize\[
\begin{array}{c|l}
H_1&51,52,2\mid 3,[10,16]_\ast\mid 45,94,101,102,103,104\mid 1,0\mid 9,8\\
&[50,46]_\ast,[95,100]_\ast,[93,67]_\ast,[18,23]_\ast,[30,25]_\ast,[32,37]_\ast,[44,38]_\ast,31,24,17,\\
&[66,53]_\ast,4,5,6,7\\\hline
H_2&47,96,48\mid [97,104]_\ast\mid [95,90]_\ast\mid 49,0\mid 41,40\\
&[46,42]_\ast,[35,1]_\ast,[50,76]_\ast,83,84,[77,82]_\ast,[89,85]_\ast,36,37,38,39\\\hline
I_1&19,36,2\mid 37,54,71,72,73,90,89,88,105\mid [35,30]_\ast\mid 1,0\mid 3,20\\
&[18,4]_\ast,[21,25]_\ast,[42,38]_\ast,[55,59]_\ast,76,75,74,[91,104]_\ast,[87,77]_\ast,[60,70]_\ast,\\
&[53,43]_\ast,26,27,28,29\\\hline
I_2&51,68,34\mid 85,84,83,[100,105]_\ast\mid [67,62]_\ast\mid 17,0\mid 33,16\\
&[50,45]_\ast,[28,32]_\ast,[15,1]_\ast,[18,27]_\ast,[44,35]_\ast,[52,61]_\ast,[78,69]_\ast,[86,99]_\ast,82,\\
&81,80,79\\
\end{array}
\]}

{\scriptsize\[
\begin{array}{c|l}
J_1&87,116,58\mid [117,126]_\ast\mid [115,110]_\ast\mid 29,0\mid 57,28\\
&[86,76]_\ast,[47,56]_\ast,[27,1]_\ast,[30,46]_\ast,[75,59]_\ast,[88,109]_\ast\\\hline
J_2&31,60,2\mid 61,90,[119,126]_\ast\mid [59,54]_\ast\mid 1,0\mid 3,32\\
&[30,4]_\ast,[33,44]_\ast,[73,62]_\ast,[91,118]_\ast,[89,74]_\ast,[45,53]_\ast\\
\end{array}
\]}

{\scriptsize\[
\begin{array}{c|l}
K_1&123,112,2\mid 113,102,91,92,103,114,125,124,135,146,147,148\mid [111,106]_\ast\mid 1,0\mid 3,14\\
&[122,115]_\ast,[126,134]_\ast,[13,4]_\ast,15,[136,145]_\ast,[24,16]_\ast,[27,36]_\ast,25,26,\\
&[37,47]_\ast,58,69,70,59,[48,57]_\ast,[68,60]_\ast,[71,90]_\ast,[101,93]_\ast,104,105\\\hline
K_2&119,130,120\mid 131,132,11,22,21,[142,148]_\ast\mid 129,128,7,8,9,10\mid 121,0\mid 109,108\\
&[118,110]_\ast,[99,105]_\ast,[94,89]_\ast,[78,86]_\ast,[75,66]_\ast,55,44,33,32,43,54,53,52,51,\\
&40,41,42,31,30,29,18,19,20,[141,133]_\ast,[122,127]_\ast,[6,1]_\ast,[12,17]_\ast,[28,23]_\ast,\\
&[34,39]_\ast,[50,45]_\ast,[56,65]_\ast,76,77,88,87,98,97,96,95,106,107\\
\end{array}
\]}

\paragraph{Verification.}
For \(2\le X\le31,\ 2\le D\le9,\ 0\le j\le50\), reconstruction
of all \(12{,}240\) pairs confirmed the leg lengths, offset
permutations, allowed differences and disjoint marks. Direct gcd
tests covered every edge for starts \(1,\ldots,p\) in each pair.
The insertion and extension arguments prove the result for all
parameters.

\subsection{An obstruction to consecutive marks}
The freedom to use nonconsecutive marks matters even for jumps
of a single prime length. For the next proposition normalize
an endpoint offset \(w\) of an edge of difference 11 by
\(w-8\bmod 11\).

\begin{proposition}\label{prop:progression24-block}
Let \(j\ge2\). In any two-template cover of
\(T(1,1;2+2j,6,8,2;24+20j)\) using only differences 1 and 11,
neither mark set contains four cyclically consecutive residues
including 3.
\end{proposition}
\begin{proof}
If one set contains such a block, the other avoids it, since
a common mark would invalidate both templates for the same start.
In this other row the extreme offsets 0 and \(z=44+22j\)
both have normalized residue 3. Neither can be incident to an
edge of difference 11, so both are leaves. All differences are
odd. The two outer branching vertices belong to the larger
bipartition class, since all five leg lengths are even. Thus
they receive even offsets and the middle tip receives an odd
offset. The path between the two extreme offsets therefore has
length at most \(2j+12\), the maximum distance between exterior tips.

Put \(q=z/11=2j+4\). If the net number of forward jumps of
length 11 on this path from 0 to \(z\) is \(k\), its length
is at least \(|k|+11|q-k|\). This exceeds \(q+8\) unless
\(k=q\). Hence at most eight unit steps occur and their signed
sum is zero. Let \(a,b\) be the numbers of steps from 3 to
the first residues outside the forbidden block in the positive
and negative directions, respectively. Then \(a+b=5\).
Before the first long jump the path must ascend at least \(a\)
unit steps. After the last long jump it must ascend at least
\(b\) unit steps to reach \(z\). Indeed, the initial and final
unit runs are monotone by injectivity. At least five ascending
and five descending unit steps are required, a contradiction.
\end{proof}

\begin{example}[Sharpness of the unit-step bound]\label{thm:companion89}
For \(j=2\) the tree \(T(1,1;6,6,8,2;64)\) has order 89.
The following rows in the same notation have complementary marks
\[
 M_P=\{0,1,2,5,6,7\},\qquad M_Q=\{3,4,8,9,10\}.
\]
{\scriptsize\[
\begin{array}{c|l}
P&57,68,58\mid 79,78,77,76,87,88\mid 67,66,65,64,75,86\mid 47,36,25,14,3,2,1,0\mid 69,80\\
&56,55,54,53,[42,46]_\ast,[35,31]_\ast,[20,24]_\ast,[13,4]_\ast,[15,19]_\ast,[30,26]_\ast,[37,41]_\ast,\\
&[52,48]_\ast,[59,63]_\ast,[74,70]_\ast,[81,85]_\ast\\\hline
Q&71,72,60\mid [83,88]_\ast\mid 61,[50,54]_\ast\mid 59,58,57,56,67,68,69,70\mid 49,48\\
&[82,73]_\ast,[62,66]_\ast,55,[44,39]_\ast,[28,33]_\ast,[22,17]_\ast,[6,11]_\ast,[0,5]_\ast,[16,12]_\ast,\\
&[23,27]_\ast,[38,34]_\ast,45,46,47\\
\end{array}
\]}

Each row permutes \(0,\ldots,88\). The 23 jumps of size 11
in \(P\) and the 18 in \(Q\) give the displayed sets, and all
other differences are one. Thus the two rows cover every start.
The block through 3 in \(Q\) has length two.
In row \(P\) the path between the extreme offsets is
\[
 0,1,2,3,14,25,36,47,58,57,68,79,78,77,76,87,88.
\]
It uses eight forward jumps of length 11 and exactly four unit
steps in each direction, attaining the unit-step bound in
Proposition~\ref{prop:progression24-block}.
\end{example}

\chapter{Long pendant paths}\label{nav:chap:pendant-paths}

\section{General long pendant-path extensions}\label{nav:sec:long-pendant}
The preceding section used two accessible labels at a fixed root. We now remove that requirement for long even paths, by exploiting the two possible end blocks for the original graph. We also obtain an endpoint theorem for coprimality graphs of integer intervals.

\subsection{Interior endpoints of coprime Hamiltonian paths}

We use the special even-interval Hamiltonian cycle stated with Theorem~\ref{thm:interval-hamiltonicity}, deleting a prescribed boundary edge when a path is needed.

\begin{theorem}[Central even endpoints]\label{thm:central-even-path}
Let $k\ge8$ be even, let $Q_k=\prod_{3\le p<k,\ p\text{ prime}}p$, and let $J=[b,c]$ be an interval of $s$ integers with $Q_k>s-1$. Let $y$ be an even integer in $J$ with
\[
 y-b\ge2k,\qquad c-y\ge2k.
\]
Then the coprimality graph of $J$ has a Hamiltonian path starting at $y$. If $J$ has even length and its unique multiple of $Q_k$ is an even endpoint, the same conclusion holds for an odd $y$ satisfying the two inequalities.
\end{theorem}
\begin{proof}
There is at most one multiple $z$ of $Q_k$ in $J$. Call it exceptional when it exists. Any even subinterval of length $m\ge k$ whose endpoints are not exceptional has a special Hamiltonian cycle by the cited result, since $Q_k\mid Q_m$ and hence neither endpoint is divisible by $Q_m$. Signed reflection permits interchange of left and right.

We first record a path construction. For an odd prime $p<k$ with $p\nmid y-1$, suppose $c-y$ is even and the block
\[
 B=[y+p-2,c]
\]
has a special Hamiltonian cycle. Start with $y,y+1,\ldots,y+p-3$ (just $y$ when $p=3$). Traverse $B$ starting at $y+p-2$ and ending at $y+p-1$, by deleting its first boundary edge from the cycle. Join to $y-1$ and continue downwards to $b$. The joining edge has difference $p$ and is coprime. All intervals are disjoint in this traversal; the even block length $c-y-p+3$ is at least $k$. The reflected construction works to the left with the condition $p\nmid y+1$.

If $s$ is odd and $b,c$ are odd, a Hamiltonian cycle of $J$ itself suffices. If $s$ is odd and $b,c$ are even, apply Lemma~\ref{lem:central-odd-even}, which actually requires only the margins $2k-4$ in this case.

Now suppose $s$ is even, and orient so $b$ is even and $c$ is odd. For even $y$, if $z=c$, then $y+1\ne z$ by the margin hypothesis, so $Q_k\nmid y+1$. Choose a prime factor $p$ of $Q_k$ not dividing $y+1$ and use the leftward construction; its two block endpoints lie strictly below $z$. Otherwise use $d=4$ or $8$ such that $y+d-2$ is not exceptional. The block $[y+d-2,c]$ has even length at least $k$ and neither endpoint is exceptional. Begin with $y,\ldots,y+d-3$, traverse the special cycle block from $y+d-2$ to $y+d-1$, then jump to $y-1$ and continue down to $b$. The jump has power-of-two difference $d$ and both endpoints are odd. Finally, if $z=b$ is the even endpoint and $y$ is odd, use the original rightward construction: $c-y$ is even, $y-1\ne b=z$ by the margins, so an odd prime factor $p<k$ of $Q_k$ does not divide $y-1$. Neither block endpoint is exceptional. This also proves the final assertion.
\end{proof}

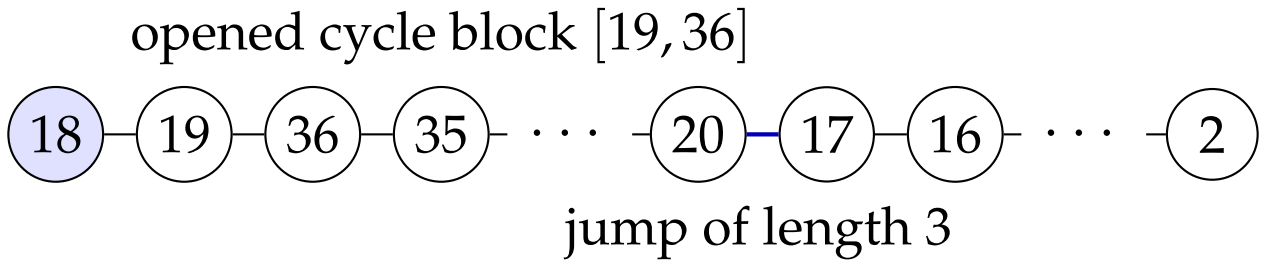
\begin{figure}[htbp]
\centering
\begin{tikzpicture}[n/.style={circle,draw,fill=white,inner sep=2pt,minimum size=6mm,font=\small}]
\node[n,fill=blue!12] (a) at (0,0) {18};
\node[n] (b) at (.85,0) {19};
\node[n] (c) at (1.7,0) {36};
\node[n] (d) at (2.55,0) {35};
\node (e) at (3.4,0) {$\cdots$};
\node[n] (f) at (4.25,0) {20};
\node[n] (g) at (5.1,0) {17};
\node[n] (h) at (5.95,0) {16};
\node (i) at (6.8,0) {$\cdots$};
\node[n] (j) at (7.65,0) {2};
\draw (a)--(b)--(c)--(d)--(e)--(f);
\draw[blue!70!black,thick] (f)--(g);
\draw (g)--(h)--(i)--(j);
\node[font=\small] at (2.55,.65) {opened cycle block $[19,36]$};
\node[font=\small] at (4.65,-.65) {jump of length $3$};
\end{tikzpicture}
\caption[A Hamiltonian path starting at a central even integer]{A coprime Hamiltonian path on $[2,36]$ starting at $18$. The ellipses represent the consecutive decreasing runs. The special cycle on $[19,36]$ is opened at its first boundary edge.}
\label{fig:central-even-path}
\end{figure}

\subsection{A universal even-path extension}

\begin{definition}[Odd accessibility at a root]\label{def:odd-accessibility}
For a rooted graph $(H,v)$, say that $v$ is \emph{odd-accessible} on a specified starting parity if every interval of that parity and order $|V(H)|$ has a coprime labeling of $H$ with an odd label at $v$. No single template is required.
\end{definition}

The path-attachment operation for prescribed-interval prime labelings appears in Vijayalakshmi and Arockiamary~\cite[Theorem 3.2.1]{VijayalakshmiArockiamary2021Operations}. Retaining a labeling and appending increasing consecutive labels requires coprimality of the first new edge, which holds when the attachment vertex receives the previous largest label but not in general at a prescribed vertex. A fixed-root all-start assertion with an arbitrary positive attachment length cannot hold: attaching one leaf at the center of the uniformly prime star $K_{1,15}$ produces $K_{1,16}$, which is not uniformly prime~\cite{tree:ZhangLi2026}. Our result retains the fixed-root requirement and uses a sufficient length bound. In the same paper the all-start assertion for two disjoint equal even cycles (Theorem 3.1.1) fails for $C_4\cup C_4$ on $[420,427]$, since 420 has only one coprime neighbor in that interval.

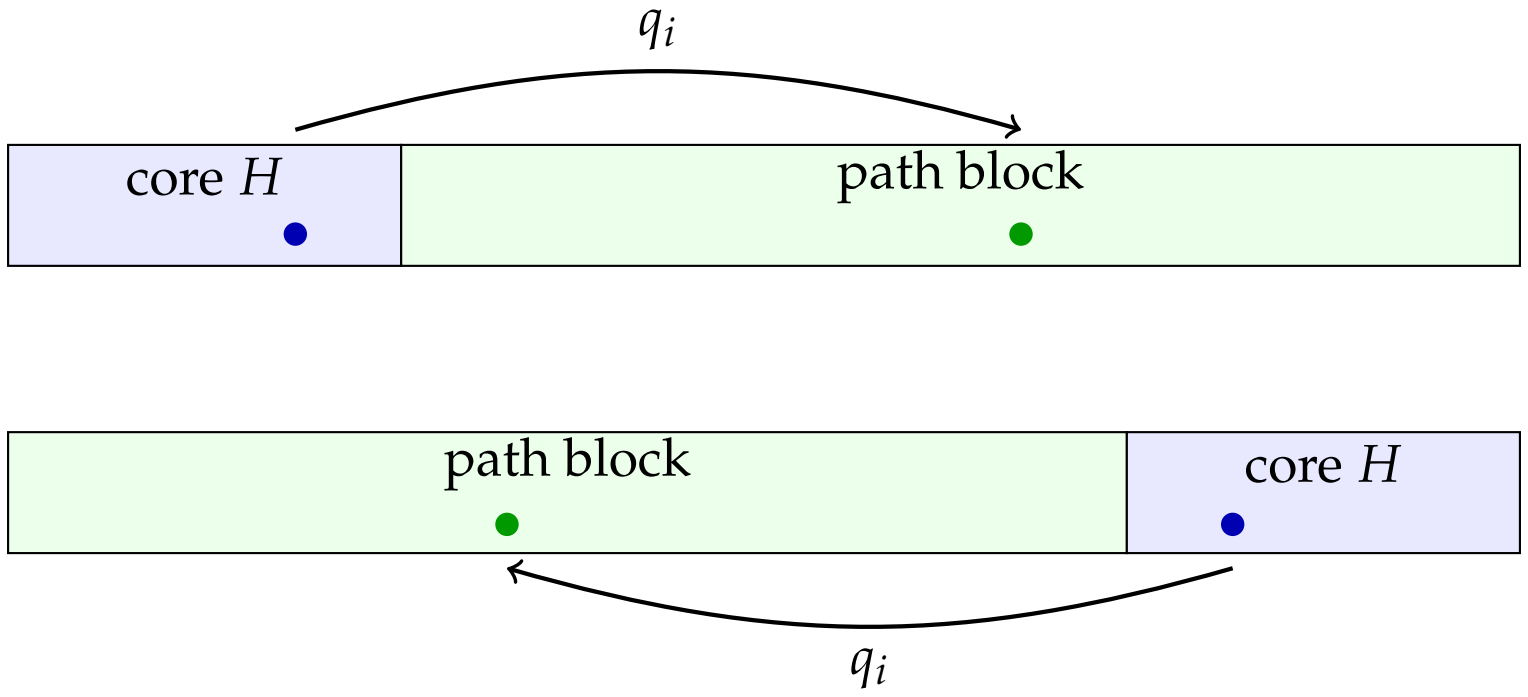
\begin{figure}[htbp]
\centering
\begin{tikzpicture}[font=\small, block/.style={draw,rounded corners=2pt,minimum height=9mm}]
\path[draw,fill=blue!9] (0,1.0) rectangle (2.6,1.8);
\path[draw,fill=green!8] (2.6,1.0) rectangle (10,1.8);
\node at (1.3,1.59) {core $H$};
\node at (6.3,1.59) {path block};
\fill[blue!70!black] (1.9,1.21) circle (2.2pt);\fill[green!60!black] (6.7,1.21) circle (2.2pt);
\draw[->,thick] (1.9,1.9) to[bend left=16] node[above] {$q_i$} (6.7,1.9);
\path[draw,fill=green!8] (0,-.9) rectangle (7.4,-.1);
\path[draw,fill=blue!9] (7.4,-.9) rectangle (10,-.1);
\node at (3.7,-.31) {path block};
\node at (8.7,-.31) {core $H$};
\fill[blue!70!black] (8.1,-.71) circle (2.2pt);\fill[green!60!black] (3.3,-.71) circle (2.2pt);
\draw[->,thick] (8.1,-1.0) to[bend left=16] node[below] {$q_i$} (3.3,-1.0);
\end{tikzpicture}
\caption[Two placements for a general rooted extension]{The same rooted graph is placed at opposite ends of the interval, giving distinct root labels. A prime jump connects an appropriate root to a central label of the remaining path block.}
\label{fig:two-core-placements}
\end{figure}

\begin{theorem}[Linear-length pendant-path extension]\label{thm:general-long-pendant}
Let $H$ be a uniformly prime graph of order $M\ge1$ and $v$ any vertex of $H$. Adjoin a path of length $s$ at $v$, where
\[
 s\ge L(M):=\max\{193,16M\}.
\]
The resulting graph is uniformly prime in each of the following cases:
\begin{enumerate}
\item $s$ is even, without any condition on the root;
\item $s$ is odd, $M$ is even, and $v$ is odd-accessible on both starting parities;
\item $s$ is odd, $M$ is odd, and $v$ is odd-accessible on at least one starting parity.
\end{enumerate}
For $M$ even and $s$ odd, the graph has coprime labelings on all odd-start intervals without the odd-accessibility assumption.
\end{theorem}
\begin{proof}
Put $N=M+s$ and $k=2\lfloor s/32\rfloor$. Thus $k\ge12$, $2k\le s/8$ and $N\le17s/16<17k+34<2k^2<Q_k$ by~\eqref{eq:tadpole-primorial}. The full interval contains at most one multiple $z$ of $Q_k$. Write
\[
 B_0=\max\{M+2k,\lceil\sqrt N\rceil\}.
\]
The numerical assumptions give $B_0\le3s/16$ (in particular $\sqrt{17s/16}+1\le3s/16$ for $s\ge193$). By two applications of Bertrand's postulate choose odd primes
\[
 B_0<q_1<2B_0<q_2<4B_0\le s-2k.
\]
Both are larger than $\sqrt N$. Consequently no nonzero difference of two labels in the full interval is divisible by both primes.

There are two placements of the core: at the first $M$ labels or the last $M$ labels. Label $H$ in these blocks, with root labels $x_1,x_2$. The blocks are disjoint, so $x_1\ne x_2$. For either placement, moving from its root label by $q_i$ in the direction of the remaining block reaches a label $y$ at distance at least $2k$ from both ends of that block, since $q_i\in[M+2k,s-2k]$. If the root and this label are coprime and the block has a Hamiltonian path starting at $y$, appending that path completes the construction. A Hamiltonian block permits any starting label. An odd root can also be joined to a Hamiltonian block by a power of two: the distances to that block form $[D_0,D_0+s-1]$ with $1\le D_0\le M$, and the least power of two at least $D_0$ is at most $2D_0-1\le D_0+s-1$ whenever $s\ge M$. Figure~\ref{fig:two-core-placements} records the two placements.

First suppose $s$ is even. At least one remaining block is Hamiltonian: their four endpoints are distinct, and by $Q_s\ge Q_k>N-1$ at most one of these endpoints is divisible by $Q_s$. If both are Hamiltonian, choose a prime $q_i$ not dividing $x_1-x_2$. At least one root is not divisible by that prime, so its placement works.

If exactly one block is non-Hamiltonian, let $w$ be its endpoint divisible by $Q_s$. It is the unique exceptional integer $z$, and is divisible by both $q_i$ because $q_i<s$. Let $x$ be the root label for the placement with the Hamiltonian remaining block. If $x\ne w$, choose $q_i\nmid x-w$, which implies $q_i\nmid x$. If $x=w$ is odd, use a power of two instead. The remaining case is $x=w$ even. Switch to the other placement, whose root label $x'$ differs from $w$. Choose $q_i\nmid x'-w$. The other remaining block has even length and the exceptional even endpoint $w$; Theorem~\ref{thm:central-even-path} therefore gives a Hamiltonian path starting at either parity of the selected central label. This completes case 1.

If $s$ is odd and $M$ even, the full order is odd. On odd-start intervals both remaining blocks have odd length and odd start and are Hamiltonian. As before choose $q_i\nmid x_1-x_2$. On even-start intervals both remaining blocks start even. Use odd-accessibility to take $x_1,x_2$ odd. Choose $q_i\nmid x_1-x_2$; at least one of the two odd roots is not divisible by $q_i$, and that placement supplies a coprime jump. The selected label $y$ is even, and Theorem~\ref{thm:central-even-path} provides a Hamiltonian path from it.

If $s$ and $M$ are odd, the full order is even. One remaining block starts odd and the other starts even. The core for the odd-start remaining block starts even. If odd-accessibility is available on even starts, use an odd root there and a power of two. Otherwise use the odd-accessibility hypothesis on the other core, which starts odd. First try the even-start core, with root label $x$. If $x$ is odd use a power of two; if some $q_i\nmid x$, use that prime with the Hamiltonian remaining block. Otherwise $q_1,q_2$ divide $x$. The other core has an odd root label $x'$ distinct from $x$. Choose $q_i\nmid x-x'$, so $q_i\nmid x'$. The corresponding central label in the even-start remaining block is even. Apply Theorem~\ref{thm:central-even-path} once more.
\end{proof}

\begin{corollary}[Near-equal core and path lengths]\label{cor:long-pendant-prime-gap}
There is an absolute constant $C$ such that, for all sufficiently large $M$, the conclusions of Theorem~\ref{thm:general-long-pendant} remain valid under the weaker length condition
\[
 s\ge M+C M^{0.525}.
\]
\end{corollary}
\begin{proof}
The case $s\ge16M$ follows from the theorem. Otherwise $N<17M$. By the prime number theorem we may use an even $k=2\lceil\log(17M)\rceil$ with $Q_k>N-1$ for sufficiently large $M$. In particular $k=O(\log M)$. The common central difference interval in the proof of the theorem is $[M+2k,s-2k]$. The short-interval prime theorem of Baker, Harman and Pintz~\cite{BakerHarmanPintz2001} supplies two distinct primes in $[M+2k,M+2k+O(M^{0.525})]$ by two applications on disjoint short intervals. On increasing $C$, these primes lie in the common difference interval, and their product exceeds $N$. In the even-path case, the two remaining even blocks still have four distinct endpoints and $Q_s\ge Q_k>N-1$. All applications of Theorem~\ref{thm:central-even-path} use the margins $2k$. The power-of-two choice for an odd root uses only $s\ge M$, as noted in the proof of Theorem~\ref{thm:general-long-pendant}. Thus the entire argument applies.
\end{proof}

\begin{corollary}[Lengthening a pendant path]\label{cor:even-lengthening}
Every pendant path of a uniformly prime graph can be lengthened by any even number of edges beyond a linear threshold in the original order. More generally, one can adjoin a single even-length path of any length at least $L(M)$ at any prescribed vertex of a uniformly prime graph of order $M$.
\end{corollary}
\begin{proof}
For lengthening, use its existing leaf as the distinguished root in Theorem~\ref{thm:general-long-pendant}; otherwise use the prescribed vertex directly.
\end{proof}

\begin{figure}[htbp]
\centering
\begin{tikzpicture}[dot/.style={circle,fill=black,inner sep=2.2pt},root/.style={circle,fill=blue!70!black,inner sep=2.8pt},ext/.style={circle,fill=green!50!black,inner sep=2.2pt},font=\small]
\node[root] (v) at (0,0) {};
\node[dot] (l) at (-1,-.85) {};\node[dot] (r) at (1,-.85) {};
\node[dot] (ll) at (-1.5,-1.65) {};\node[dot] (lr) at (-.5,-1.65) {};
\node[dot] (rl) at (.5,-1.65) {};\node[dot] (rr) at (1.5,-1.65) {};
\draw (v)--(l)--(ll) (l)--(lr) (v)--(r)--(rl) (r)--(rr);
\node[ext] (p1) at (.6,.65) {};\node[ext] (p2) at (1.25,.65) {};\node[ext] (p3) at (1.9,.65) {};
\draw[green!50!black,thick] (v)--(p1)--(p2)--(p3)--(2.2,.65);
\node at (2.5,.65) {$\cdots$};\node[ext] (p4) at (3.15,.65) {};\draw[green!50!black,thick] (2.8,.65)--(p4);
\node at (1.8,1.2) {$s\text{ even},\ s\ge194$};
\node[anchor=east] at (-1.55,-.85) {$B_2$};
\end{tikzpicture}
\caption[A perfect binary tree with a long attached path]{The seven-vertex perfect binary tree with an even pendant path at its root. Theorem~\ref{thm:general-long-pendant} gives uniform primality for every even $s\ge194$; the dots and ellipsis show the long path schematically.}
\label{fig:binary-tree-long-path}
\end{figure}
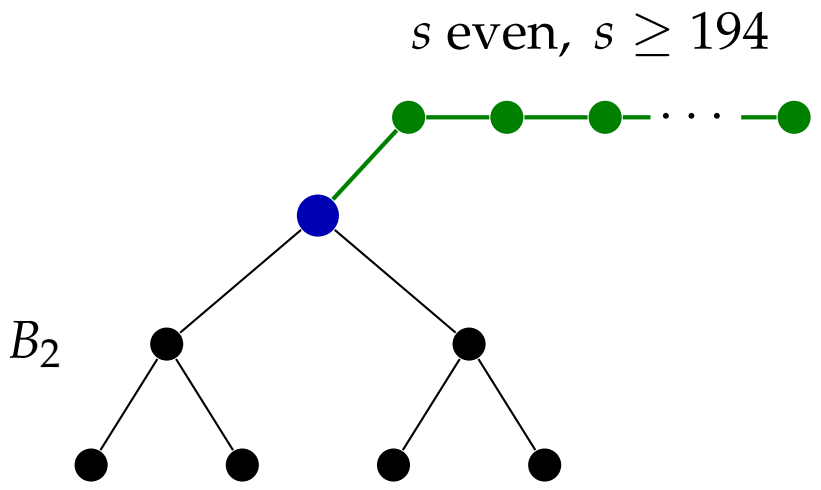

For example, the construction applies to the perfect binary trees of Theorem~\ref{thm:perfect-binary}, with a long even path attached at any prescribed vertex (Figure~\ref{fig:binary-tree-long-path}).

\subsection{Access to odd cycle and stem labels}

\begin{lemma}[An odd cycle with an accessible consecutive odd--odd edge]\label{lem:odd-cycle-access}
For every odd $m\ge3$ and odd $b$, the odd-start block $[b,c]$ of length $m$ has a Hamiltonian cycle with its unique odd--odd edge incident to some vertex $x$ coprime to $b-1$. The vertex $x$ is odd.
\end{lemma}
\begin{proof}
For $m=3$ take $x=b$. For $m\ge5$ first consider the even block $[b+1,c]$. If it is Hamiltonian, insert $b$ into the edge joining $b+1$ and $b+2$ of a special Hamiltonian cycle. The inserted edges have differences one and two, with the latter joining odd integers. Take $x=b$.

Otherwise $b+1$ or $c$ is divisible by $Q_{m-1}$. The even block $[b,c-1]$ is Hamiltonian: for $m\ge7$ this follows from $Q_{m-1}>m-1$ and the four distinct endpoints, and for $m=5$ the two starts differ by one modulo three, so the two blocks cannot both be bad. Insert $c$ into the boundary edge joining $c-2$ and $c-1$. Take $x=c-2$, which is incident to the odd--odd edge. Its difference from $b-1$ is $m-2$. Every prime divisor of $m-2$ is odd and less than $m-1$. If $Q_{m-1}\mid b+1$, then $b-1\equiv-2$ modulo each such prime. If $Q_{m-1}\mid c$, then $c-2\equiv-2$ modulo each. In either case the desired gcd is one. The uniqueness of the odd--odd edge follows from the numbers of odd and even labels in the odd-start block.
\end{proof}

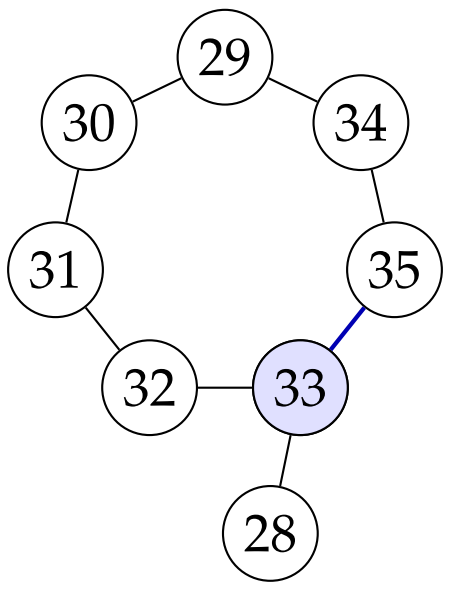
\begin{figure}[htbp]
\centering
\begin{tikzpicture}[n/.style={circle,draw,fill=white,inner sep=2pt,font=\small,minimum size=6mm}]
\foreach \i/\ang in {29/90,30/141.43,31/192.86,32/244.29,33/295.71,35/347.14,34/398.57}{\node[n] (v\i) at (\ang:1.15) {\i};}
\draw (v29)--(v30)--(v31)--(v32)--(v33);
\draw[blue!70!black,thick] (v33)--(v35);
\draw (v35)--(v34)--(v29);
\node[n] (v28) at (.3,-2.0) {28};
\draw (v33)--(v28);
\node[n,fill=blue!12] at (v33) {33};
\end{tikzpicture}
\caption[An odd cycle with an odd-accessible attachment]{The block $[29,35]$ with preceding label $28$. The even block $[30,35]$ is not Hamiltonian; inserting $35$ into the other end block produces the odd--odd edge $33$--$35$ and permits attachment at $33$.}
\label{fig:odd-cycle-access}
\end{figure}

\begin{corollary}[Odd access on a tadpole]\label{cor:tadpole-odd-access}
For $U_{m,t}$, the following labelings are available.
\begin{enumerate}
\item If $m$ and $t$ are odd, every cycle vertex at prescribed cyclic distance $d$ from the attachment ($0\le d\le\lfloor m/2\rfloor$) is odd-accessible on both parities. The same construction works on odd-start intervals when $m$ is odd and $t$ is even.
\item If $m$ is even, the attachment and every cycle vertex at even cyclic distance from it are odd-accessible on both parities, for any $t\ge1$.
\item If $m$ is even and $t$ is odd, on even-start intervals the attachment can receive an odd label with alternating tail and cycle. On odd-start intervals the attachment can receive an even label with alternating tail and cycle.
\end{enumerate}
\end{corollary}
\begin{proof}
For item 1 choose an odd-start cycle end block as in Theorem~\ref{thm:tadpole-classification} and label the tail consecutively, reflecting if necessary so the tail is before the cycle. Lemma~\ref{lem:odd-cycle-access} provides a root incident to the sole odd--odd edge, coprime to the adjacent tail label. For odd $d$ follow the direction crossing that edge first; for even $d$ follow the other direction. Neither route wraps around the cycle, and the label at distance $d$ is odd. Cycle reflection fixes the first root and exchanges the two positions at distance $d$, so the prescribed vertex can receive that label.

For item 2 use the even-cycle construction of Theorem~\ref{thm:tadpole-classification}. It has contiguous cycle labels and the first tail edge is consecutive, with the cycle root at an endpoint of its cycle block. If this root label is even, the adjacent tail label is odd; assign the cycle root instead to the next label inside the cycle block, which is odd and has difference two from the tail label. Rotate the Hamiltonian cycle to make this change. Every even cycle on a balanced interval alternates parity, so the claim follows.

For item 3 on even starts use the saturation of the even-label independent set, as in Theorem~\ref{thm:two-leaf-even-cycles}. On odd starts the simple end-block construction has even root. In the exceptional single-jump construction of Theorem~\ref{thm:tadpole-classification}, the jump difference is odd: in the $m=4$ case the full order is odd so $D=N-1$ is even, and all the other choices in the proof are odd prime powers. The signed upper endpoint $C$ is odd, and the cycle root $C-d+m$ in that construction is even. All tail edges have odd difference, so the labels alternate along it. The cycle block is balanced and therefore alternates as well.
\end{proof}

\begin{theorem}[Long arms at distinct cycle roots]\label{thm:long-distinct-roots}
Let $M=m+r$ and $s\ge L(M)$. The graph $A_{m,d;r,s}$ is uniformly prime in the following cases:
\begin{enumerate}
\item $s$ is even and either $m$ is even or $r$ is odd;
\item $r$ is odd, without restrictions on $m,d$;
\item $m$ is even and $d$ is even;
\item $m$ is odd, $r$ is even, $s$ is odd, and $r\ge m$.
\end{enumerate}
Thus when both arms are odd there is no restriction on cycle length or attachment distance, apart from the stated relative length condition. For sufficiently large $M$, the bound $L(M)$ in all four cases may be replaced by $M+C M^{0.525}$ with an absolute constant $C$.
\end{theorem}
\begin{proof}
Use $H=U_{m,r}$, with the second attachment as root. Item 1 follows from Theorem~\ref{thm:general-long-pendant} and the tadpole classification. For odd $r,s$, if $m$ is odd then $M$ is even and Corollary~\ref{cor:tadpole-odd-access}(1) supplies odd access on both starts. If $m$ is even then $M$ is odd; the target has an odd label on even starts when $d$ is even, or on odd starts when $d$ is odd, by part 3 of that corollary. For even $m,d$ and even $r$, $M$ is even and part 2 supplies odd access on both starts.

In item 4, the full order is even, and we orient the entire interval to start odd. The first $M$ labels form an odd-start block and the remaining odd-length block starts even. Since $r$ is even, the cycle of $U_{m,r}$ can lie at either end of its core block. Corollary~\ref{cor:tadpole-odd-access}(1) labels the second root oddly in both cases. The two cycle blocks are disjoint when $r\ge m$, so these two root labels are distinct. Using the $k,q_1$ of the preceding theorem, $q_1>M$ cannot divide both labels. Choose the root not divisible by $q_1$ and join it to the central even label at difference $q_1$ in the remaining block using Theorem~\ref{thm:central-even-path}. The improved length bound follows from Corollary~\ref{cor:long-pendant-prime-gap}, whose proof supplies the same central prime jumps.
\end{proof}

\begin{theorem}[Unbalanced odd-cycle forks]\label{thm:long-fork-odd-full}
Let $m$ be odd, $\ell\ge0$ and $r\ge1$, put $M=m+\ell+r$, and suppose
\[
 s\ge\max\{195,20(M+1)\}.
\]
Then $F_{m,\ell;r,s}$ is uniformly prime if and only if it satisfies the independence condition in Proposition~\ref{prop:two-leaf-alpha}.
\end{theorem}
\begin{proof}
Only sufficiency needs proof. If $s$ is even, the admissible parities imply $\ell+r$ is odd. The core $U_{m,\ell+r}$ is uniformly prime, and Theorem~\ref{thm:general-long-pendant} allows attachment of the even arm at distance $\ell$ from its cycle.

Suppose $s$ is odd. If $\ell$ is odd, the result follows directly from Theorem~\ref{thm:odd-stem-complete}.

If $\ell$ is even and $r$ odd, the core $U_{m,\ell+r}$ has even order and odd tail. Its even-label independent set has size $M/2=(m-1)/2+(\ell+r+1)/2$. The two summands are the respective independence numbers of the odd cycle and of the disjoint path of $\ell+r$ external vertices. Thus each part must attain equality. On an odd-order path the maximum independent set is unique and consists of positions $1,3,\ldots,\ell+r$; hence the first tail vertex is even-labeled, forcing the cycle root odd, and labels alternate in parity along the tail. Thus the proposed branch vertex at even distance $\ell$ admits an odd label on every start. Apply Theorem~\ref{thm:general-long-pendant}(2).

It remains that $\ell,r$ are even. Orient the interval to start odd at $a$, possible because its order is even. The first $M$ labels form an odd-start interval, and the final odd-length interval starts even. Let $D=m+\ell$. The core $U_{m,\ell+r}$ has two consecutive-tail labelings, using an odd-start cycle at either end. The proposed branch labels are respectively $x_1=a+D-1$ and $x_2=a+r$, both odd. If these are distinct, the prime jump $q_1>M$ from the proof of Theorem~\ref{thm:general-long-pendant} is coprime to at least one of them. Use the central even endpoint on the remaining block.

If the labels coincide, then $r=D-1$. Use the cycle-first construction. When $\ell=0$, write $x=a+m-1$ for the cycle root; the tail begins at $x+1$. If $3\nmid x+1$, the root can instead be assigned $x-2$ by rotating the cycle, as this is coprime to $x+1$. Otherwise $3\nmid x$. When $\ell\ge2$, we have $r=D-1\ge4$, and the branch label $x$ is odd. If $5\mid x$, reverse the consecutive five-label tail block starting at $x-1$. It lies entirely on the external path, since $\ell\ge2$ and $r\ge4$. The two boundary differences are five and $x-1\equiv4\pmod5$, so the reversal gives a second odd branch label $x+2$. Otherwise $5\nmid x$.

In each of these cases we have either two accessible odd root labels or an odd root label coprime to $p=3$ or $5$. In the latter case choose a power of $p$ in $[M+2k,s-2k]$, with $k=2\lfloor s/32\rfloor$ as above: this interval contains such a power since
\[
 p(M+2k)\le5(s/20+s/8)=7s/8\le s-2k.
\]
It gives a coprime central even label in the final interval. In the former case use $q_1$. Apply Theorem~\ref{thm:central-even-path} to complete the odd arm.
\end{proof}

\begin{corollary}[Long even-cycle forks]\label{cor:long-even-fork}
Let $m$ be even, $M=m+\ell+r$ and $s\ge L(M)$. Then $F_{m,\ell;r,s}$ is uniformly prime if $s$ is even, or $\ell+r$ is odd, or $\ell=0$.
\end{corollary}
\begin{proof}
The tadpole core $U_{m,\ell+r}$ is uniformly prime. For even $s$ use Theorem~\ref{thm:general-long-pendant}(1). When $\ell+r$ is odd and $s$ odd, the core order is odd; by Corollary~\ref{cor:tadpole-odd-access}(3), the branch vertex is odd-accessible on even starts for even $\ell$, and on odd starts for odd $\ell$. For $\ell=0$ the root itself is odd-accessible on both starting parities by part 2 of that corollary. These give the remaining cases.
\end{proof}

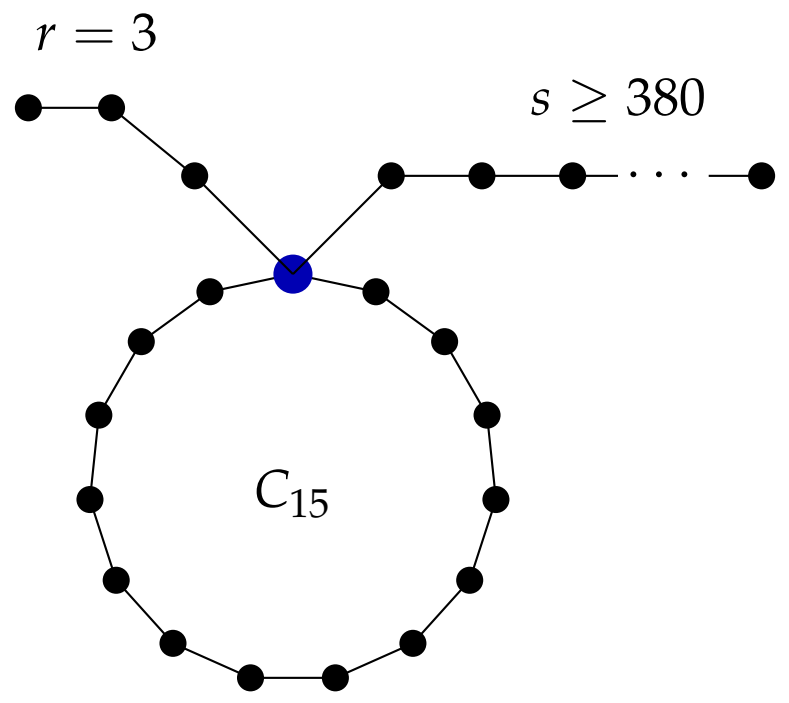
\begin{figure}[htbp]
\centering
\begin{tikzpicture}[dot/.style={circle,fill=black,inner sep=1.8pt},root/.style={circle,fill=blue!70!black,inner sep=2.6pt},font=\small]
\foreach \i in {0,...,14}{\coordinate (v\i) at ({90+24*\i}:1.35);\node[dot] at (v\i) {};}
\draw (v0)--(v1)--(v2)--(v3)--(v4)--(v5)--(v6)--(v7)--(v8)--(v9)--(v10)--(v11)--(v12)--(v13)--(v14)--(v0);
\node[root] at (v0) {};
\draw (v0)--(-.65,2.0)--(-1.2,2.45)--(-1.75,2.45);
\foreach \p in {(-.65,2.0),(-1.2,2.45),(-1.75,2.45)}{\node[dot] at \p {};}
\draw (v0)--(.65,2)--(1.25,2)--(1.85,2);
\foreach \p in {(.65,2),(1.25,2),(1.85,2)}{\node[dot] at \p {};}
\node at (2.45,2) {$\cdots$};\draw (1.85,2)--(2.15,2);
\node[dot] at (3.1,2) {};\draw (2.75,2)--(3.1,2);
\node at (-1.3,2.95) {$r=3$};
\node at (2.15,2.5) {$s\ge380$};
\node at (0,-.1) {$C_{15}$};
\end{tikzpicture}
\caption[An odd composite-cycle fork with an unbounded long arm]{The common-root family $F_{15,0;3,s}$ is uniformly prime for every $s\ge380$ by Theorem~\ref{thm:long-fork-odd-full}, although the cycle length is not a prime power. The ellipsis represents the remaining vertices of the long arm.}
\label{fig:long-composite-fork}
\end{figure}

\begin{remark}
Theorem~\ref{thm:general-long-pendant} is a closure result for every uniformly prime graph, not only for unicyclic graphs. Theorem~\ref{thm:long-fork-odd-full} settles the two-leaf independence criterion for odd-cycle forks with one sufficiently long arm, and Theorem~\ref{thm:long-distinct-roots} includes every pair of odd arms under its relative length hypothesis. 
\end{remark}

\section{Simultaneous pendant paths and long-arm classification}\label{nav:sec:balanced-arms}
A single long path can be added at an arbitrary vertex by Theorem~\ref{thm:general-long-pendant}. To treat comparable arm lengths, however, one cannot first add one of the two arms and then use that theorem on the enlarged core. We instead add both paths in one step, exchanging their two blocks when necessary.

\subsection{Two paths on the same interval}

\begin{lemma}[Two sets of prime jumps]\label{lem:two-arm-prime-jumps}
Let $M\ge3$, $s,t\ge M+2$, $N=M+s+t$, and put $h=\min(s,t)$, $R=M+\max(s,t)$. Consider the following arithmetic conditions:
\begin{equation}\label{eq:two-arm-jumps}
\begin{gathered}
 k\ge8\text{ even},\qquad Q_k>N-1,\\
 [M+2k,h-2k]\text{ contains two primes larger than }\sqrt N,\\
 [R+2k,s+t-2k]\text{ contains two primes larger than }\sqrt N.
\end{gathered}
\end{equation}
They hold in each of the following regimes:
\begin{enumerate}
\item $h\ge\max(400,16M)$ and $\max(s,t)\le5h/4$;
\item $h\ge M+C R^{0.525}$ for a sufficiently large absolute constant $C$, provided $R$ is sufficiently large.
\end{enumerate}
\end{lemma}
\begin{proof}
In the first regime put $k=2\lfloor h/32\rfloor$. Then $k\ge24$, $2k\le h/8$, and $N\le37h/16<37k+74<2k^2<Q_k$ by~\eqref{eq:tadpole-primorial}. Set $B=\max(M+2k,\lceil\sqrt N\rceil)\le3h/16$. Nagura's prime interval theorem~\cite{Nagura1952} supplies a prime between $x$ and $6x/5$ for $x\ge25$. Applying it twice in succession gives two different primes between $B$ and $(36/25)B<h-2k$. Both exceed $\sqrt N$. Apply it twice also with $x=R+2k$. Since $M+2k\le3h/16$ and $\max(s,t)\le5h/4$,
\[
 \frac{36}{25}(R+2k)
 \le \frac{36}{25}\left(\max(s,t)+\frac{3h}{16}\right)
 < \max(s,t)+\frac{7h}{8}\le s+t-2k.
\]
This supplies the second pair.

For the second regime take $k=2\lceil\log(2R)\rceil$. The prime number theorem gives $\log Q_k\sim k$, so $Q_k>N-1$ for large $R$ since $N\le2R$. The lower bound for the first interval can be raised to $B=\max(M+2k,\lceil\sqrt N\rceil)$ at a cost of at most $\sqrt{2R}+1$ in its length. Both intervals then have length at least $C R^{0.525}-O(\sqrt R+\log R)$, and their lower endpoints are $O(R)$. Two applications of the short-interval prime theorem of Baker, Harman and Pintz~\cite{BakerHarmanPintz2001} on disjoint subintervals supply two distinct primes in each interval on enlarging $C$. All four primes exceed $\sqrt N$.
\end{proof}

\begin{figure}[htbp]
\centering
\begin{tikzpicture}[font=\small]
\path[draw,fill=blue!10] (0,1.2) rectangle (2.4,2);
\path[draw,fill=green!9] (2.4,1.2) rectangle (6.2,2);
\path[draw,fill=orange!9] (6.2,1.2) rectangle (10,2);
\node at (1.2,1.69) {core $H$};\node at (4.3,1.69) {near block};\node at (8.1,1.69) {far block};
\fill[blue!70!black] (.85,1.45) circle (2pt);\fill[blue!70!black] (1.65,1.45) circle (2pt);
\fill[green!60!black] (4.4,1.45) circle (2pt);\fill[orange!80!black] (8.2,1.45) circle (2pt);
\draw[->] (.85,2.02) to[bend left=16] node[above] {$P_{\rm near}$} (4.4,2.02);
\draw[->] (1.65,1.18) to[bend right=14] node[below] {$P_{\rm far}$} (8.2,1.18);
\path[draw,fill=orange!9] (0,-1.15) rectangle (3.8,-.35);
\path[draw,fill=green!9] (3.8,-1.15) rectangle (7.6,-.35);
\path[draw,fill=blue!10] (7.6,-1.15) rectangle (10,-.35);
\node at (1.9,-.64) {far block};\node at (5.7,-.64) {near block};\node at (8.8,-.64) {core $H$};
\fill[orange!80!black] (1.8,-.9) circle (2pt);\fill[green!60!black] (5.6,-.9) circle (2pt);
\fill[blue!70!black] (8.35,-.9) circle (2pt);\fill[blue!70!black] (9.15,-.9) circle (2pt);
\draw[->] (8.35,-.33) to[bend right=16] node[above] {$P_{\rm near}$} (5.6,-.33);
\draw[->] (9.15,-1.17) to[bend left=14] node[below] {$P_{\rm far}$} (1.8,-1.17);
\end{tikzpicture}
\caption[Simultaneous near and far pendant-path blocks]{Two disjoint core placements, with the near and far prime pairs connecting roots to central labels of the corresponding arm blocks. The order of the two paths can be exchanged in either placement.}
\label{fig:two-arm-blocks}
\end{figure}
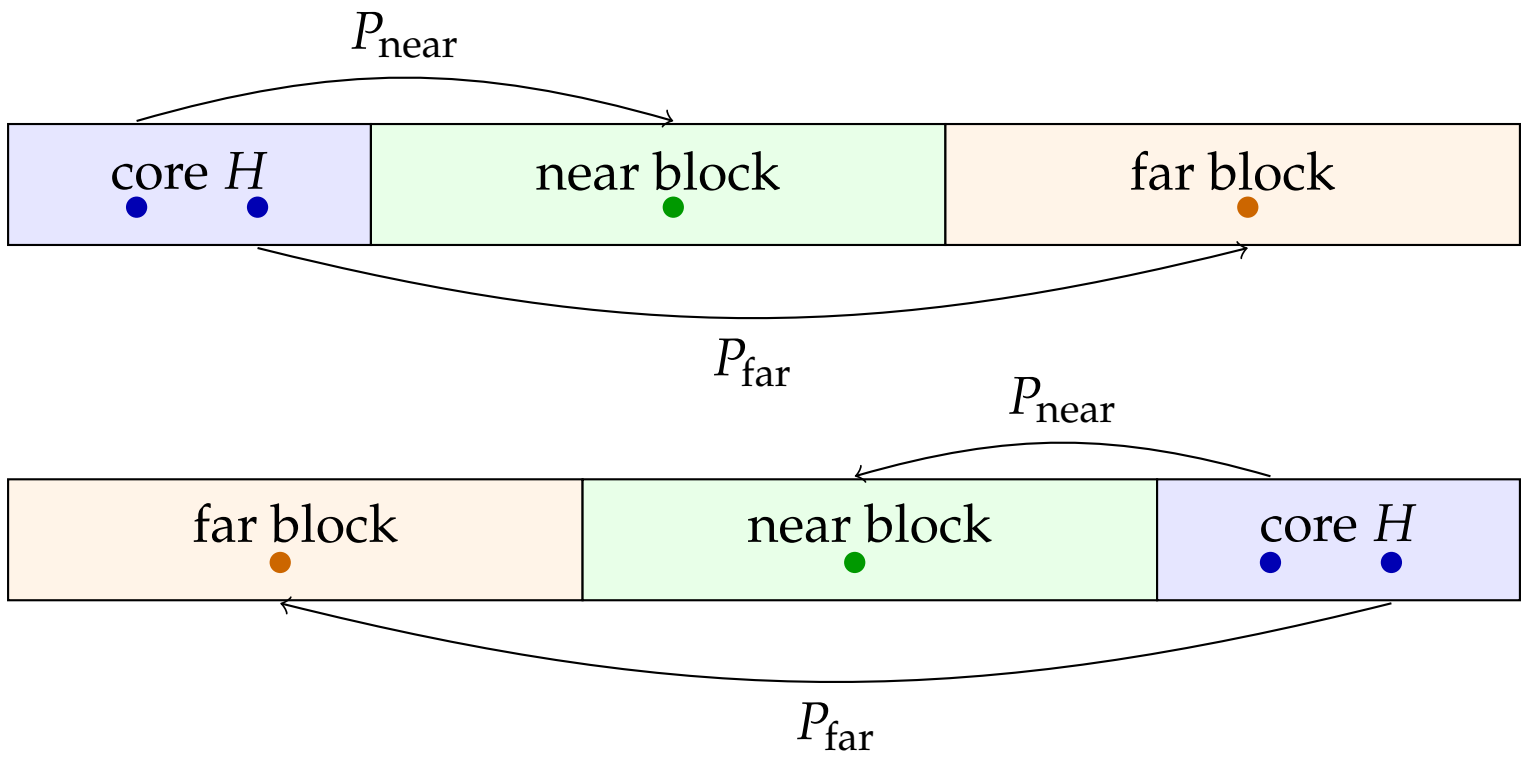

\begin{theorem}[Simultaneous extension at two distinct roots]\label{thm:two-arm-simultaneous}
Let $H$ be uniformly prime of order $M\ge3$ with distinct specified vertices $u,v$. Attach disjoint paths of lengths $s,t$ at $u,v$, respectively, and assume~\eqref{eq:two-arm-jumps}. The resulting graph is uniformly prime in the following cases:
\begin{enumerate}
\item $s,t$ are both even;
\item exactly one of $s,t$ is odd, and its attachment vertex is odd-accessible on both starting parities when $M$ is even, or on odd starts when $M$ is odd.
\end{enumerate}
In particular the conclusion holds under either numerical regime of Lemma~\ref{lem:two-arm-prime-jumps}.
\end{theorem}
\begin{proof}
Write the interval as $[a,a+N-1]$. Use the core at the first $M$ labels or at the last $M$ labels; for each placement the remaining two blocks can be ordered in either way. Call the arm block adjacent to the core the near block and the other the far block. The two pairs of primes in~\eqref{eq:two-arm-jumps} are denoted by $P_{\rm near},P_{\rm far}$, respectively. Every near-prime jump from any root label towards the near block (in either placement and either block order) lands at a label at least $2k$ from both its endpoints. Indeed, the common interval of permitted differences contains $[M+2k,h-2k]$. Similarly for the far block the common interval contains $[M+\max(s,t)+2k,s+t-2k]$. Figure~\ref{fig:two-arm-blocks} shows the placements.

Call a label near-bad or far-bad if it is divisible by both primes in $P_{\rm near}$ or both primes in $P_{\rm far}$, respectively. Globally there is at most one label of each type, since the product of either prime pair exceeds $N$. The two core intervals are disjoint. In a fixed core labeling with no root that is both near-bad and far-bad, one can assign its roots to the near and far blocks so that the near root is not near-bad and the far root is not far-bad. To see this, a near-bad root must be assigned far, and a far-bad root must be assigned near; these restrictions do not conflict when the roots are distinct and no root has both properties. If either assigned root is good for its block, select a prime of the corresponding pair not dividing it.

In case 2 choose the core labeling respecting the odd-accessibility hypothesis whenever the odd-length block starts even. This is possible for either block order: within a fixed placement reversing the order of one even and one odd block does not change the starting parity of the odd block, as seen in signed coordinates with the core first. If $M$ is odd the odd block starts even exactly when the core starts odd; if $M$ is even the hypothesis covers either starting parity. Thus an odd-start odd block is Hamiltonian, and an even-start odd block admits the selected central even label as a Hamiltonian-path endpoint by Theorem~\ref{thm:central-even-path}.

Only the even blocks can fail to accept an arbitrary central label. Any non-Hamiltonian even block has an endpoint divisible by the product of all odd primes less than its length. There can be at most one such integer $w$ among the endpoints of all candidate blocks, since $Q_k>N-1$ and all block lengths exceed $k$. If it exists, $w$ is near-bad because both near primes are less than $h$. Also, an even block with exceptional endpoint $w$ even accepts central starting labels of either parity by Theorem~\ref{thm:central-even-path}.

Suppose first that no candidate even block is non-Hamiltonian. If one core labeling contains a root bad for both prime pairs, the other core labeling has neither type of bad root, by disjointness and uniqueness. Otherwise either core may be used. Assign roots to blocks as above.

Suppose next that $w$ exists. In offsets from $a$, the complete lists of possible arm-block endpoints for the first and last core placements are
\[
 \{M,N-1,M+s-1,M+s,M+t-1,M+t\},\qquad
 \{0,s+t-1,s-1,s,t-1,t\}.
\]
Their intersection can consist only of internal split endpoints because $h\ge M+2$. For $|s-t|\le1$ the lists are disjoint since $M\ge3$. If $w$ belongs to both lists, then $|s-t|\ge2$; in each placement the two possible internal split pairs are disjoint. Neither core contains $w$. Consequently no root is near-bad, and at least one of the disjoint cores contains no far-bad root. In that core choose the order of the arm blocks avoiding $w$. This makes all blocks usable and both required jumps coprime.

It remains that $w$ occurs in just one of the lists. Try the other placement first, which has no non-Hamiltonian even block in either order. If its root assignment is possible, we are done. If not, some root label $x$ is bad for both prime pairs. In particular $x=w$, since $w$ is near-bad. The only endpoint in the other placement's list that can belong to this core is the extreme label of the full interval on the side of this core: all interior endpoints are outside it since $h\ge M+2$. Hence $w$ is that extreme label.

For case 1, if $w$ is odd, assign its root to the near block. Instead of a prime jump, use a power of two to a label in that Hamiltonian block: the distance interval is $[D_0,D_0+l-1]$ with $D_0\le M\le l$, and contains a power of two. The other root is far-good. If $w$ is even, use the opposite core; neither of its roots is bad for either prime pair because $w$ was bad for both. Any non-Hamiltonian even block has exceptional even endpoint $w$ and accepts central labels of either parity. For case 2, use that opposite core and put the odd block at the far end, containing the extreme $w$. The even block now has neither endpoint equal to $w$ and is Hamiltonian. Both roots are good for both prime pairs and the odd block accepts its label by the odd-accessibility hypothesis. These cases complete the proof.
\end{proof}

\begin{theorem}[Two odd roots, arbitrary arm parities]\label{thm:two-arm-odd-roots}
Under~\eqref{eq:two-arm-jumps}, suppose the two specified roots of a uniformly prime graph can simultaneously receive odd labels on every interval. They may coincide. Then attaching paths of lengths $s,t$ gives a uniformly prime graph, with no parity restriction on the lengths.
\end{theorem}
\begin{proof}
Use also the middle core block, after the first $s$ labels and before the final $t$ labels. Both paths then use near-prime jumps in opposite directions. If neither root is near-bad, choose a coprime prime jump for each. Its endpoint is even and central, so Theorem~\ref{thm:central-even-path} supplies the path whatever the parity of its block.

If a middle root is near-bad, neither of the two disjoint outer core placements contains that label (all three core intervals are disjoint since $s,t>M$). At least one outer core also contains no far-bad label. In this core both roots can receive odd labels, and either block order works with one near and one far prime jump. All selected path endpoints are central even labels as before. When the two roots coincide, the two jumps land in disjoint path blocks, hence label different new vertices.
\end{proof}

\begin{corollary}[No restriction on the relative lengths]\label{cor:two-arm-all-lengths}
There is an absolute constant $C$ such that the conclusions of Theorems~\ref{thm:two-arm-simultaneous} and~\ref{thm:two-arm-odd-roots} hold whenever
\[
 \min(s,t)\ge M+C M^{0.525}.
\]
In particular, any uniformly prime graph of order $M\ge3$ admits even paths of independently chosen lengths beyond this bound at any two distinct specified vertices.
\end{corollary}
\begin{proof}
Put $h=\min(s,t)$ and $z=\max(s,t)$. If $z\le100h$, the second regime of Lemma~\ref{lem:two-arm-prime-jumps} follows on increasing $C$: if $h<2M$ then $M+z\le201M$; if $h\ge2M$, then $h-M\ge h/2$ dominates any fixed constant times $(101h)^{0.525}$ for large $h$. Enlarging $C$ covers the bounded range of $h$ and ensures $h\ge M+2$.

If $z>100h$, first replace the longer added path by length $z_0\in\{h,h+1\}$ of the same parity as $z$. None of the root hypotheses changes. The previous argument supplies the two-path extension with lengths $h,z_0$, of order at most $M+2h+1\le3h+1$. Lengthen the second path by the even number $z-z_0>99h-1$. This exceeds both $193$ and $16(3h+1)$ because $h\ge M+2\ge5$. Apply Theorem~\ref{thm:general-long-pendant} at its leaf.
\end{proof}

\subsection{An even leaf at a tadpole}

\begin{lemma}[Even-leaf tadpoles]\label{lem:even-leaf-tadpole}
If $m$ is even and $t\ge2$, every interval of order $m+t$ admits a prime labeling of $U_{m,t}$ in which its leaf receives an even label. In particular the vertex adjacent to its leaf is odd-accessible on both starting parities.
\end{lemma}
\begin{proof}
When $t$ is odd and the interval starts even, the usual independence saturation gives an even leaf, as in Corollary~\ref{cor:tadpole-odd-access}. First consider any of the remaining cases in which the cycle can occupy an end block of the interval. Label the cycle there and choose the cycle root at the endpoint nearest the complementary tail block. Orient the labels so the tail block is at the right. Label the tail consecutively. If its last label is even, nothing more is needed. If its last label $C$ is odd and $t\ge3$, replace the final three labels $C-2,C-1,C$ by $C-2,C,C-1$. The new nonconsecutive edge has difference two between odd labels, and the final label is even. For $t=2$, simply reverse both tail labels; the new first tail edge from the cycle root has difference two between odd labels.

It remains to consider the exceptional single-jump construction of Theorem~\ref{thm:tadpole-classification}, with its notation $a,C,D,d,j$. In signed coordinates the leaf is $a$ and the final run away from the cycle is the descending block $[a,C-d]$. When $a$ is even there is nothing to do. If $a$ is odd, and this block has at least three labels, replace the final run $a+2,a+1,a$ by $a+2,a,a+1$. The new nonconsecutive edge joins odd labels of difference two, and the new leaf is even. Thus it suffices to choose the jump with $d\le D-2$ whenever the signed initial label $a$ is odd.

For $m\ge6$ the choices in the tadpole proof already satisfy $d\le D-2$, except possibly the case $t=m-1$, $D=2(m-1)$. There, putting $n=m-1$, choose a prime $n<p<2n-2$, so $d=p\le D-3$. Such a prime exists by Nagura's theorem for $n\ge25$; for odd $5\le n<25$, the primes $7,11,11,13,17,17,19,23,23,29$ suffice in order. The reflection and congruence arguments of the tadpole proof still apply, since $n<p<2n$.

For $m=4$ the exceptional case with odd $D$ uses the even jump $8$ and is already oriented with $C$ odd and $a$ even. If $D$ is even, the exceptional case satisfies $6\mid D$. When $D\ge12$, the odd integer $D-7\ge5$ is two modulo three, hence has an odd prime divisor $p\equiv2\pmod3$. It cannot divide $D$, since a common prime would divide $7$. After reflection if necessary we have $p\nmid C$; use $d=p\le D-7$. Its residue modulo three is exactly the allowed residue in the single-jump construction. The only remaining case is $m=4,t=3,D=6$. For odd starts, use the following offset permutations, in the order of the four cyclic vertices beginning at the root, followed by the three tail vertices:
\[
 (0,1,2,3;4,6,5),\quad
 (0,2,3,4;1,6,5),\quad
 (0,2,6,5;1,4,3).
\]
The first works if $3\nmid a$; if $3\mid a$, the second works when $5\nmid a+1$, and the third when $5\mid a+1$. The gcd conditions follow from differences one, powers of two between odd labels, and in the respective cases differences three or five. The leaf offset is odd in every template. This proves the lemma.
\end{proof}

\begin{figure}[htbp]
\centering
\begin{tikzpicture}[n/.style={circle,draw,fill=white,minimum size=6mm,inner sep=2pt,font=\small}]
\foreach \i/\j in {5/0,4/1,3/2,2/3,1/4,0/5}{\node[n] (v\i) at ({1.25*\j},.7) {$a+\i$};}
\draw (v5)--(v4)--(v3)--(v2)--(v1)--(v0);
\foreach \i/\j in {5/0,4/1,3/2,2/3,0/4,1/5}{\node[n] (w\i) at ({1.25*\j},-.7) {$a+\i$};}
\draw (w5)--(w4)--(w3)--(w2);
\draw[blue!70!black,thick] (w2)--(w0);
\draw (w0)--(w1);
\node[n,fill=green!10] at (w1) {$a+1$};
\node[anchor=east,font=\small] at (-.5,.7) {Before};
\node[anchor=east,font=\small] at (-.5,-.7) {After};
\end{tikzpicture}
\caption[Making the leaf even in a tadpole path]{For odd $a$, a consecutive final run descending to $a$ is changed at its last three labels. The new leaf $a+1$ is even and its neighbor $a$ is odd.}
\label{fig:even-leaf-tadpole}
\end{figure}
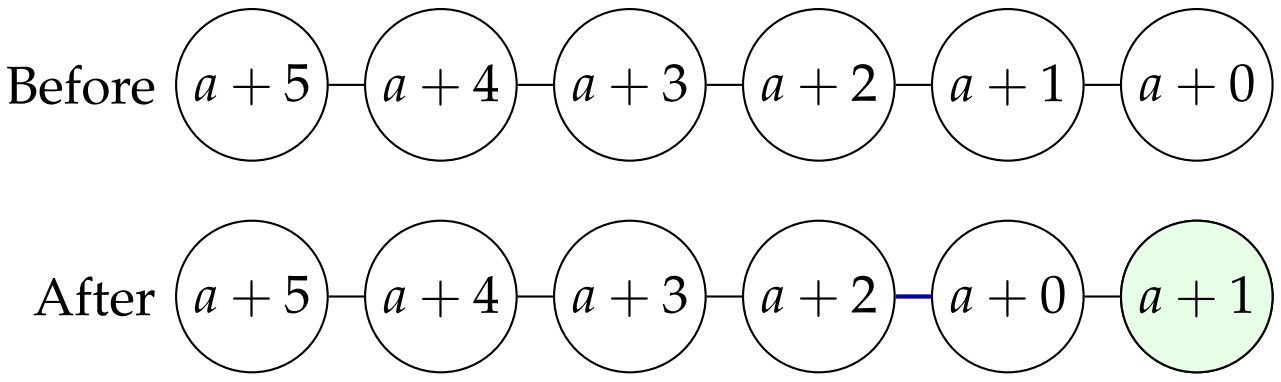

\pagebreak[4]
\subsection{All two-leaf shapes with sufficiently long arms}

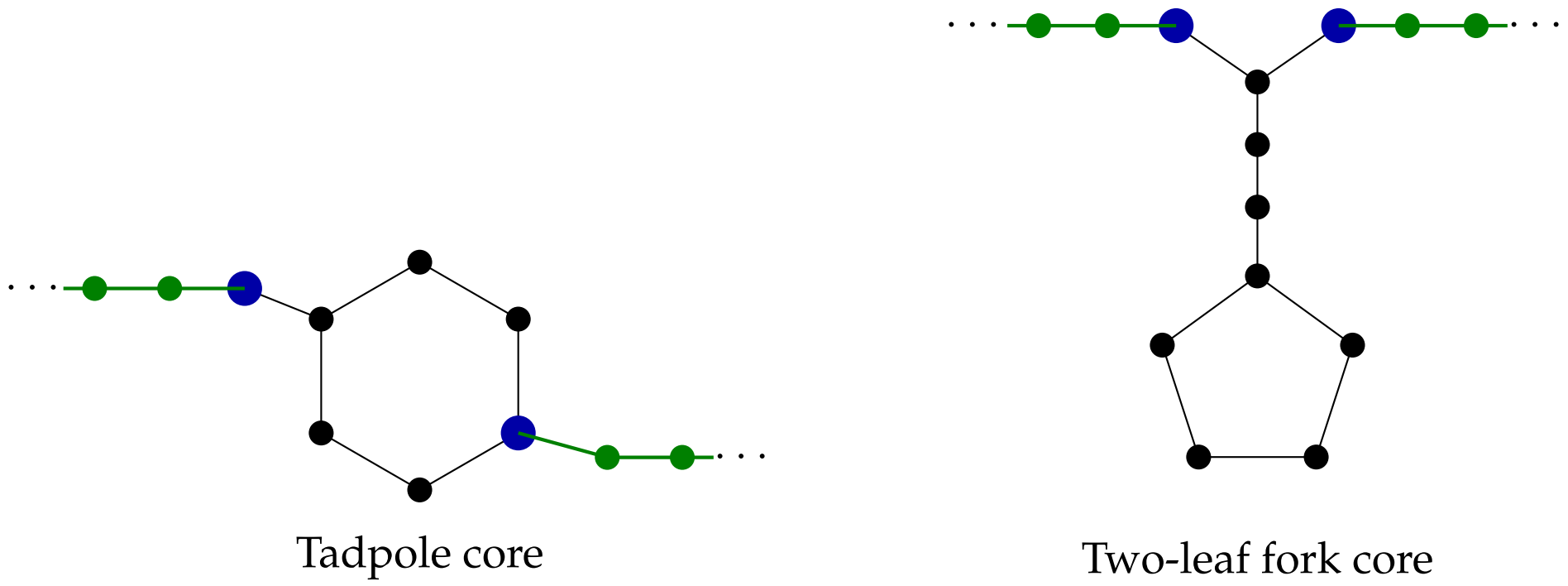
\begin{figure}[htbp]
\centering
\begin{tikzpicture}[dot/.style={circle,fill=black,inner sep=2pt},root/.style={circle,fill=blue!65!black,inner sep=2.8pt},added/.style={circle,fill=green!50!black,inner sep=2pt},font=\small]
\begin{scope}
\foreach \i in {0,...,5}{\coordinate (v\i) at ({90+60*\i}:.91);\node[dot] at (v\i) {};}
\draw (v0)--(v1)--(v2)--(v3)--(v4)--(v5)--(v0);
\draw (v1)--(-1.4,.7);\node[root] at (-1.4,.7) {};
\node[root] at (v4) {};
\draw[green!50!black,thick] (-1.4,.7)--(-2.0,.7)--(-2.6,.7)--(-2.85,.7);
\node[added] at (-2.0,.7) {};\node[added] at (-2.6,.7) {};\node at (-3.07,.7) {$\cdots$};
\draw[green!50!black,thick] (v4)--(1.5,-.65)--(2.1,-.65)--(2.35,-.65);
\node[added] at (1.5,-.65) {};\node[added] at (2.1,-.65) {};\node at (2.6,-.65) {$\cdots$};
\node at (0,-1.45) {Tadpole core};
\end{scope}
\begin{scope}[xshift=6.7cm]
\foreach \i in {0,...,4}{\coordinate (w\i) at ({90+72*\i}:.8);\node[dot] at (w\i) {};}
\draw (w0)--(w1)--(w2)--(w3)--(w4)--(w0);
\draw (w0)--(0,1.35)--(0,1.85)--(0,2.35);
\node[dot] at (0,1.35) {};\node[dot] at (0,1.85) {};\node[dot] at (0,2.35) {};
\draw (0,2.35)--(-.65,2.8) (0,2.35)--(.65,2.8);
\node[root] at (-.65,2.8) {};\node[root] at (.65,2.8) {};
\draw[green!50!black,thick] (-.65,2.8)--(-1.2,2.8)--(-1.75,2.8)--(-2.0,2.8);
\node[added] at (-1.2,2.8) {};\node[added] at (-1.75,2.8) {};\node at (-2.25,2.8) {$\cdots$};
\draw[green!50!black,thick] (.65,2.8)--(1.2,2.8)--(1.75,2.8)--(2.0,2.8);
\node[added] at (1.2,2.8) {};\node[added] at (1.75,2.8) {};\node at (2.25,2.8) {$\cdots$};
\node at (0,-1.45) {Two-leaf fork core};
\end{scope}
\end{tikzpicture}
\caption[Core reductions for balanced arms]{Left: extend a tadpole at its leaf and at a second cycle vertex. Right: extend both leaves of a fork with an odd cycle and odd stem. The roots are blue and the added paths green; the ellipses suppress intermediate vertices.}
\label{fig:balanced-arm-cores}
\end{figure}

\begin{theorem}[Balanced-arm classification]\label{thm:balanced-two-leaf}
Let $G$ be a connected unicyclic graph with exactly two leaves, in the notation of Proposition~\ref{prop:two-leaf-alpha}. Write $D=m$ for $A_{m,d;r,s}$ and $D=m+\ell$ for $F_{m,\ell;r,s}$. There is an absolute constant $C$ such that
\[
 \boxed{\qquad \min(r,s)\ge D+C D^{0.525}
 \quad\Longrightarrow\quad
 \left(G\text{ is uniformly prime}\ \Longleftrightarrow \alpha(G)\ge\left\lceil\frac{|V(G)|}{2}\right\rceil\right).\qquad}
\]
In particular this settles every equal-arm family, with arbitrary cycle length, stem length and attachment distance, once the common arm length exceeds this bound. An explicit sufficient bound for equal arms is
\[
 r=s\ge\max\{402,16(D+2)+2\}.
\]
\end{theorem}
\begin{proof}
We first establish sufficiency under the parity condition of Proposition~\ref{prop:two-leaf-alpha} when the two new arm lengths in the following constructions satisfy~\eqref{eq:two-arm-jumps}. We reserve a small part of an arm in a uniformly prime core and extend at two distinct vertices of that core.

For distinct cycle roots, if one arm is odd, call it $r$. Use $U_{m,1}$ as the core, lengthening its leaf by $r-1$ (even) and attaching the second arm of length $s$ at the prescribed cycle distance $d$. If $s$ is even, Theorem~\ref{thm:two-arm-simultaneous}(1) applies. If $s$ is odd, the root of that arm satisfies the odd-accessibility assumption: for odd $m$, the order $M=m+1$ is even and Corollary~\ref{cor:tadpole-odd-access}(1) supplies it on both parities; for even $m$, the core order is odd and that corollary supplies odd access on odd starts, by part 2 for even $d$ and part 3 for odd $d$. When both arms are even, the parity condition forces $m$ even. Use $U_{m,2}$ and extend by $r-2,s$, both even. These cover every admissible distinct-root case.

For a fork with even cycle, if one arm is odd, reserve one edge of it in the core $U_{m,\ell+1}$, and extend at the leaf and the proposed branch vertex by $r-1,s$. When $s$ is odd, the proposed branch vertex is odd-accessible on both starting parities: for $\ell\ge1$ it is the neighbor of the leaf by Lemma~\ref{lem:even-leaf-tadpole}, and for $\ell=0$ it is the cycle root by Corollary~\ref{cor:tadpole-odd-access}(2). When both arms are even, use $U_{m,\ell+2}$ and even extensions of lengths $r-2,s$.

For an odd-cycle fork with even stem, at least one arm is odd, say $r$. Use $U_{m,\ell+1}$, which is uniformly prime as its tail is odd, and extend at the leaf and its neighbor (the branch vertex) by $r-1,s$. The independent even labels saturate the cycle and tail, so the leaf is even and the branch odd in every labeling. Thus Theorem~\ref{thm:two-arm-simultaneous} again applies for either parity of $s$. For an odd-cycle fork with odd stem, both arms must have the same parity. If both are even, use $U_{m,\ell+2}$ with its odd tail, and extend by $r-2,s$. If both are odd, the graph $F_{m,\ell;1,1}$ is uniformly prime by Theorem~\ref{thm:odd-stem-complete}; extend its distinct leaves by $r-1,s-1$, both even. Figure~\ref{fig:balanced-arm-cores} illustrates the two core reductions.

In all these constructions the core order $M$ is at most $D+2$, and both added path lengths are at least $\min(r,s)-2$. Thus, on increasing the absolute constant $C$, the condition $\min(r,s)\ge D+CD^{0.525}$ implies the hypothesis of Corollary~\ref{cor:two-arm-all-lengths} for every core. In the equal-arm case, under the explicit bound in the theorem the two extended lengths have minimum at least $\max(400,16M)$ and differ by at most two. Hence their ratio is at most $5/4$, and Lemma~\ref{lem:two-arm-prime-jumps}(1) applies instead. Necessity follows from Theorem~\ref{uni:thm:alpha}.
\end{proof}

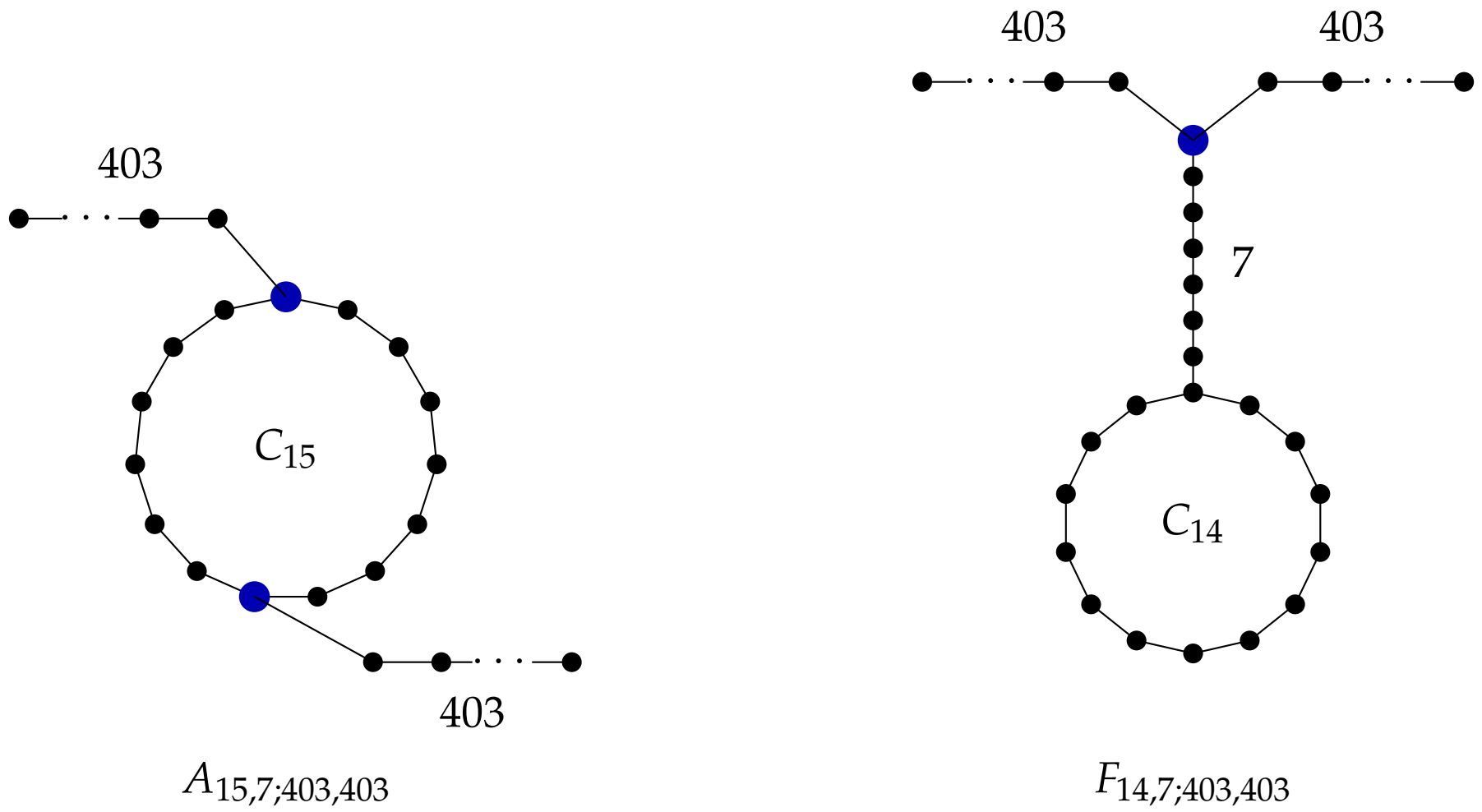
\begin{figure}[htbp]
\centering
\begin{tikzpicture}[dot/.style={circle,fill=black,inner sep=1.6pt},root/.style={circle,fill=blue!70!black,inner sep=2.5pt},font=\small]
\begin{scope}
\foreach \i in {0,...,14}{\coordinate (v\i) at ({90+24*\i}:1.22);\node[dot] at (v\i) {};}
\draw (v0)--(v1)--(v2)--(v3)--(v4)--(v5)--(v6)--(v7)--(v8)--(v9)--(v10)--(v11)--(v12)--(v13)--(v14)--(v0);
\node[root] at (v0) {};\node[root] at (v7) {};
\draw (v0)--(-.55,1.85)--(-1.1,1.85)--(-1.35,1.85);
\node[dot] at (-.55,1.85) {};\node[dot] at (-1.1,1.85) {};\node at (-1.58,1.85) {$\cdots$};\draw (-1.8,1.85)--(-2.15,1.85);\node[dot] at (-2.15,1.85) {};
\draw (v7)--(.7,-1.72)--(1.25,-1.72)--(1.5,-1.72);
\node[dot] at (.7,-1.72) {};\node[dot] at (1.25,-1.72) {};\node at (1.74,-1.72) {$\cdots$};\draw (1.98,-1.72)--(2.3,-1.72);\node[dot] at (2.3,-1.72) {};
\node at (-1.25,2.3) {$403$};\node at (1.5,-2.12) {$403$};
\node at (0,0) {$C_{15}$};
\node at (0,-2.7) {$A_{15,7;403,403}$};
\end{scope}
\begin{scope}[xshift=7.3cm,yshift=-.6cm]
\foreach \i in {0,...,13}{\coordinate (w\i) at ({90+360*\i/14}:1.05);\node[dot] at (w\i) {};}
\draw (w0)--(w1)--(w2)--(w3)--(w4)--(w5)--(w6)--(w7)--(w8)--(w9)--(w10)--(w11)--(w12)--(w13)--(w0);
\foreach \i in {1,...,7}{\coordinate (p\i) at (0,{1.05+.29*\i});\node[dot] at (p\i) {};}
\draw (w0)--(p1)--(p2)--(p3)--(p4)--(p5)--(p6)--(p7);
\node[root] at (p7) {};
\draw (p7)--(-.6,3.55)--(-1.12,3.55)--(-1.37,3.55);
\node[dot] at (-.6,3.55) {};\node[dot] at (-1.12,3.55) {};\node at (-1.6,3.55) {$\cdots$};\draw (-1.83,3.55)--(-2.18,3.55);\node[dot] at (-2.18,3.55) {};
\draw (p7)--(.6,3.55)--(1.12,3.55)--(1.37,3.55);
\node[dot] at (.6,3.55) {};\node[dot] at (1.12,3.55) {};\node at (1.6,3.55) {$\cdots$};\draw (1.83,3.55)--(2.18,3.55);\node[dot] at (2.18,3.55) {};
\node at (-1.28,4.0) {$403$};\node at (1.28,4.0) {$403$};
\node at (.4,2.1) {$7$};\node at (0,0) {$C_{14}$};
\node at (0,-2.1) {$F_{14,7;403,403}$};
\end{scope}
\end{tikzpicture}
\caption[Equal-arm graphs beyond the small-cycle classifications]{Two instances of the infinite families with equal odd arms of length $403$, using Theorem~\ref{thm:balanced-two-leaf}. Ellipses denote full paths of the indicated lengths rather than single graph edges.}
\label{fig:equal-arm-examples}
\end{figure}

For example, Figure~\ref{fig:equal-arm-examples} shows two graphs covered by the explicit equal-arm bound, with a large cycle distance and a nonzero odd stem, respectively.

\begin{remark}
The earlier general long-path results isolated certain unbalanced families. Theorem~\ref{thm:balanced-two-leaf} handles both balanced and unbalanced lengths as long as the shorter arm exceeds the stated threshold. Thus any exception outside these hypotheses lies in a short-arm regime. The theorem does not assert optimality of the exponent or the constants.
\end{remark}

\section{Split-path extensions and a finite reduction}\label{nav:sec:split-path}
The preceding long-arm classification requires both arms to exceed a threshold depending on the cycle and stem. The remaining long-arm problem arises when one arm is short and odd labels are not always accessible at the vertex at which the other, odd-length arm must be attached. We resolve this problem by assigning a single new path the labels on both sides of a middle core interval.

\subsection{Two segments of a single path}

\begin{lemma}[Both extreme endpoints from a central even label]\label{lem:central-both-extremes}
Let $J=[b,c]$ have odd length and even endpoints. Suppose $k\ge8$ is even, no element of $J$ is divisible by $Q_k$, and $y$ is even with $\min(y-b,c-y)\ge2k$. There are coprime Hamiltonian paths of $J$ from $y$ to $b$ and from $y$ to $c$.
\end{lemma}
\begin{proof}
Use the initial odd-prime construction in the proof of Theorem~\ref{thm:central-even-path} in either direction. For the rightward construction some odd prime $p<k$ does not divide $y-1$, and the even block $[y+p-2,c]$ has a special Hamiltonian cycle, as neither endpoint is divisible by $Q_k$ and its length is at least $k$. The path then ends at $b$. In the reflected construction the corresponding connector $y+1$ is not divisible by $Q_k$, so the path can end at $c$ instead.
\end{proof}

\begin{lemma}[Prime jumps for splitting an odd path]\label{lem:split-primes}
Let $M\ge3$, let $s$ be odd with $s\ge\max(1000,64M)$, and set $N=M+s$, $k=2\lfloor s/48\rfloor$. There are two odd primes $p_1,p_2$, each larger than $\sqrt N$, and an odd prime $q$ such that
\begin{align*}
 M+2k &\le p_1<p_2\le \lfloor s/4\rfloor-2k,\\
 M+\lceil s/3\rceil+2k &\le q\le M+\lfloor2s/3\rfloor-2k.
\end{align*}
Moreover $Q_k>N-1$.
\end{lemma}
\begin{proof}
We have $k\ge40$, $2k\le s/12$, and $N\le65s/64<(65/64)(24k+48)<2k^2<Q_k$ by~\eqref{eq:tadpole-primorial}. Put $B=\max(M+2k,\lceil\sqrt N\rceil)$. The hypotheses give $B\le s/10$ and $B\ge25$. Applying Nagura's theorem twice gives two primes exceeding $B$ and less than $(36/25)B\le0.144s<\lfloor s/4\rfloor-2k$. For the other interval put $B'=M+\lceil s/3\rceil+2k$. We have
\[
 \frac65 B'\le\frac65 M+\frac{s}{2}+\frac65
 <M+\frac{7s}{12}-1\le M+\lfloor2s/3\rfloor-2k,
\]
where $M\le s/64$ and $s\ge1000$. Use Nagura once more.
\end{proof}

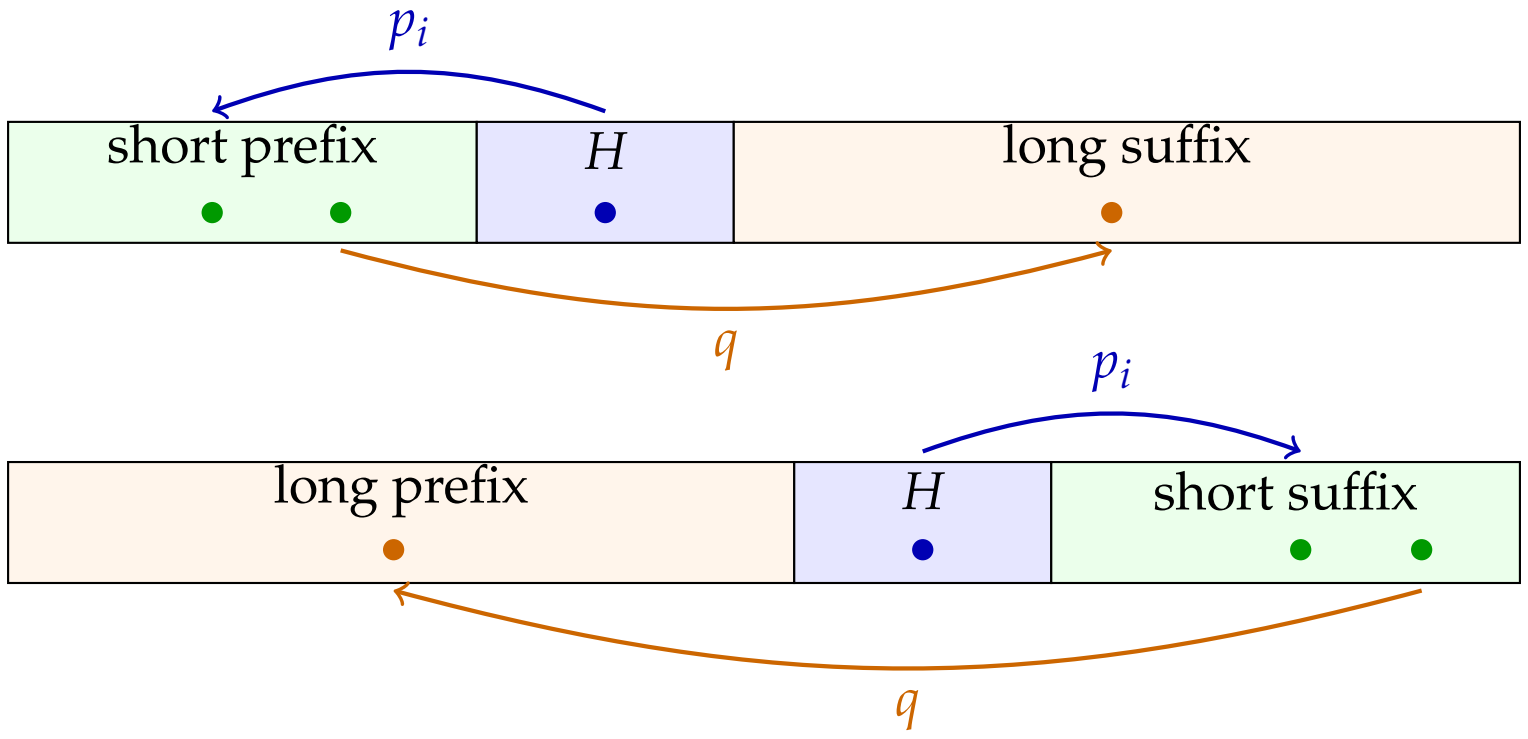
\begin{figure}[htbp]
\centering
\begin{tikzpicture}[font=\small]
\path[draw,fill=green!8] (0,1.05) rectangle (3.1,1.85);
\path[draw,fill=blue!10] (3.1,1.05) rectangle (4.8,1.85);
\path[draw,fill=orange!8] (4.8,1.05) rectangle (10,1.85);
\node at (1.55,1.66) {short prefix};\node at (3.95,1.66) {$H$};\node at (7.4,1.66) {long suffix};
\fill[blue!70!black] (3.95,1.25) circle (2pt);\fill[green!60!black] (1.35,1.25) circle (2pt);
\fill[green!60!black] (2.2,1.25) circle (2pt);\fill[orange!80!black] (7.3,1.25) circle (2pt);
\draw[->,thick,blue!70!black] (3.95,1.92) to[bend right=20] node[above] {$p_i$} (1.35,1.92);
\draw[->,thick,orange!80!black] (2.2,1.0) to[bend right=15] node[below] {$q$} (7.3,1.0);
\path[draw,fill=orange!8] (0,-1.2) rectangle (5.2,-.4);
\path[draw,fill=blue!10] (5.2,-1.2) rectangle (6.9,-.4);
\path[draw,fill=green!8] (6.9,-1.2) rectangle (10,-.4);
\node at (2.6,-.59) {long prefix};\node at (6.05,-.59) {$H$};\node at (8.45,-.59) {short suffix};
\fill[blue!70!black] (6.05,-.98) circle (2pt);\fill[green!60!black] (8.55,-.98) circle (2pt);
\fill[green!60!black] (9.35,-.98) circle (2pt);\fill[orange!80!black] (2.55,-.98) circle (2pt);
\draw[->,thick,blue!70!black] (6.05,-.33) to[bend left=20] node[above] {$p_i$} (8.55,-.33);
\draw[->,thick,orange!80!black] (9.35,-1.25) to[bend left=15] node[below] {$q$} (2.55,-1.25);
\end{tikzpicture}
\caption[One pendant path split across a middle core]{The new path begins at its root in $H$, traverses the short block, then jumps to the long block on the other side of $H$. The two drawings exchange which block is encountered first; all labels outside $H$ lie on the same new path.}
\label{fig:split-path-extension}
\end{figure}

\begin{theorem}[Split odd-path extension]\label{thm:split-odd-extension}
Let $(H,v)$ be a rooted graph of order $M\ge3$. Attach a path of odd length $s\ge\max(1000,64M)$ at $v$. The resulting graph is uniformly prime in either of the following cases:
\begin{enumerate}
\item $M$ is odd, and on every odd-start interval consisting entirely of positive or entirely of negative integers there is a coprime labeling of $H$ with an odd root label different from the first label of the interval.
\item $M$ is even, $H$ is uniformly prime, and for every positive even $b$ at least one of the two core intervals starting at $b,b+2$ admits a labeling in which the root is odd.
\end{enumerate}
The first case does not assume uniform primality of the original graph.
\end{theorem}
\begin{proof}
Use $k,p_1,p_2,q$ as in Lemma~\ref{lem:split-primes}. Call a label bad if both $p_1,p_2$ divide it. There is at most one bad label in the full interval because $p_1p_2>N$. There is also at most one multiple $z$ of $Q_k$ in that interval; these are different notions. Whenever an even block of length at least $\lfloor s/4\rfloor$ is non-Hamiltonian, its bad endpoint (in the sense of Theorem~\ref{thm:interval-hamiltonicity}) is $z$ and is divisible by both $p_i$, since $p_i<\lfloor s/4\rfloor$. In particular that endpoint is a bad label in the two-prime sense.

The constructions below place the core between a short block of length between $s/4$ and $s/3$ and a long block of complementary length between $2s/3$ and $3s/4$. A prime $p_i$ gives a central jump from any core label to either block, in the appropriate direction. Indeed the common difference range contains $[M+2k,\lfloor s/4\rfloor-2k]$. Similarly $q$ gives a central jump from any label of the short block across the core to the long block, because their common difference range contains $[M+\lceil s/3\rceil+2k,M+\lfloor2s/3\rfloor-2k]$. In particular $q$ exceeds the short block length. Figure~\ref{fig:split-path-extension} illustrates the path order.

For case 1 the full order is even. Reflect if necessary so the signed full interval starts at an odd integer $a$. First try the core at the beginning. The hypothesis gives it an odd root label $x\ne a$. The remaining interval has odd length and even start. If $x$ is not bad, the coprime prime jump $p_i$ leads to a central even label of that interval, and Theorem~\ref{thm:central-even-path} completes the arm.

Otherwise choose an even integer $L\in[s/4,s/3]$ and place the core after the first $L$ labels. This is again an odd-start core, disjoint from the initial core. Its odd root label $x'$ cannot be bad. The preceding block $P$ of length $L$ is Hamiltonian: if it were not, its offending endpoint would be divisible by both $p_i$, hence would equal $x$. But $x\ne a$ and $x<a+M<a+L-1$. Attach to a central even label $y$ of $P$ by a coprime jump $p_i$. A Hamiltonian cycle of the even block $P$ can be opened at either of the edges incident to $y$, giving two distinct odd choices for the terminal label $w$. Since $q>L$, it does not divide both choices. Use a choice coprime to $q$ and jump across the core to a central even label of the following block, of odd length $s-L$ and even start. Theorem~\ref{thm:central-even-path} completes that segment. The new path is the concatenation of the paths in $P$ and in the following block, not two separate arms.

For case 2, odd-start full intervals are already covered by the final assertion of Theorem~\ref{thm:general-long-pendant}. Suppose the full start $a$ is even. We use three middle core positions of the same even starting parity. In either range $[s/4,s/3]$ or $[2s/3,3s/4]$ there are three even prefix lengths $L$ for which the root is odd-accessible on the core starting at $a+L$, and the three core intervals are disjoint. Indeed start with the least even integer in the range and its translates by $M+4$ and $2(M+4)$, allowing an additional shift of zero or two at each position by the hypothesis. These positions stay in the range of width $s/12$, since $s\ge\max(1000,64M)$, and are separated by at least $M+2$.

If $a$ is not divisible by $Q_k$, take these three positions in the short-prefix range. At most one root label among the three cores is bad. Also at most one preceding even block is non-Hamiltonian, since its bad endpoint must be $z$ and the common first endpoint is not $z$ while the other endpoints are distinct. Choose a placement avoiding both failures. Attach the odd root to a central even label of the short Hamiltonian prefix. Exactly as in case 1, choose one of two odd terminal labels in that block coprime to $q$, and jump to a central even endpoint in the longer odd suffix, which starts even.

If $a$ is divisible by $Q_k$, choose the three core positions in the long-prefix range. Some odd root label there is not bad. Attach by $p_i$ to a central even label of the short odd suffix, which starts even. This suffix contains no multiple of $Q_k$, since $a$ is the unique such label. Lemma~\ref{lem:central-both-extremes} allows either of its two even extreme labels as the terminal label, and $q$ cannot divide both, as it exceeds the suffix length. Jump from the suitable terminal label to a central odd label of the long even prefix. If the prefix is Hamiltonian it accepts that label; if it is not, its unique exceptional endpoint is the even integer $a$, so the last assertion of Theorem~\ref{thm:central-even-path} supplies the path from that central odd label. The concatenated path uses every label outside the core exactly once. This completes case 2 and the proof.
\end{proof}

\subsection{All longer-arm cases}

\begin{theorem}[Unbalanced-arm classification without root restrictions]\label{thm:all-longer-arm}
In the notation of Proposition~\ref{prop:two-leaf-alpha}, put $D=m$ for $A$ and $D=m+\ell$ for $F$. Suppose one arm length, say $s$, satisfies
\[
 s\ge\max\{1000,64(D+r+1)\}.
\]
Then $G$ is uniformly prime if and only if it satisfies $\alpha(G)\ge\lceil |V(G)|/2\rceil$. There is no restriction on the shorter arm, on the cycle attachment distance, or on the stem length.
\end{theorem}
\begin{proof}
Necessity is Theorem~\ref{uni:thm:alpha}. Assume the admissible parity conditions. For odd-cycle forks the conclusion already follows from Theorem~\ref{thm:long-fork-odd-full}. For $A$, Theorem~\ref{thm:long-distinct-roots} covers even $s$ and all cases with odd $r$, and also even cycle length and even attachment distance. For even-cycle forks Corollary~\ref{cor:long-even-fork} covers even $s$, odd $\ell+r$, and $\ell=0$. It remains to consider the following three cases with $s$ odd.

For $A$ with odd $m$ and even $r$, the core $U_{m,r}$ has odd order $M=m+r$. On an odd-start interval choose the cycle at the last $m$ labels, with the even-length tail before it. Its labels start odd. By Lemma~\ref{lem:odd-cycle-access} and Corollary~\ref{cor:tadpole-odd-access}, the second cycle root at cyclic distance $d$ can receive an odd label. Since $r\ge2$, it belongs to this last cycle block and is not the first label of the full core. This construction holds also for signed negative intervals. Apply Theorem~\ref{thm:split-odd-extension}(1).

For $A$ with even $m,r$ and odd $d$, use the uniformly prime even-order core $U_{m,r}$. On an even-start core interval beginning at $b$, try the cycle on the final $m$ labels, starting at $b+r$. If this block is Hamiltonian, the attachment at its first label is even and the cycle alternates, giving an odd label at the second root of distance $d$. For $m=4$ a cycle start fails only when divisible by three; for $m\ge6$ the two bad residues are $0,-(m-1)$ modulo $Q_m$. They cannot include two starts separated by two, since $Q_m>2m-1$ and $m-1\ge5$. Thus at least one of the starts $b,b+2$ supplies an odd label at the prescribed root. Apply part 2 of the split odd-path theorem.

Finally for an even-cycle fork it remains that $t=\ell+r$ is even. The uniformly prime core $U_{m,t}$ has even order $M=m+t$. On an even-start interval beginning at $b$, choose the cycle at the beginning if $\ell$ is even, and at the end if $\ell$ is odd. With a consecutive tail, the proposed branch at distance $\ell$ from the cycle receives an odd label: the cycle root is odd in the first choice and even in the second. The selected cycle starts are $b$ or $b+t$, respectively. The same residue observation shows that at least one of the two core starts $b,b+2$ works. Theorem~\ref{thm:split-odd-extension}(2) completes the proof.
\end{proof}

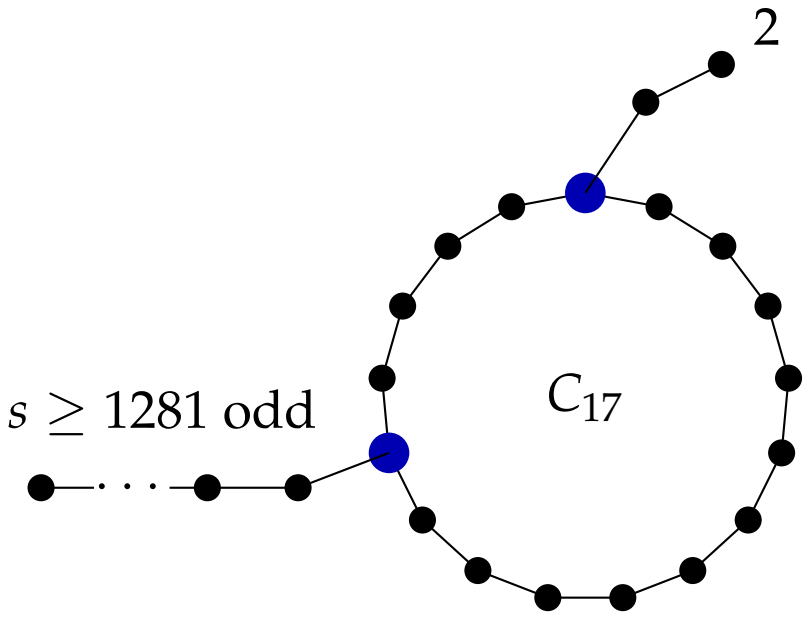
\begin{figure}[htbp]
\centering
\begin{tikzpicture}[dot/.style={circle,fill=black,inner sep=1.8pt},root/.style={circle,fill=blue!70!black,inner sep=2.7pt},font=\small]
\foreach \i in {0,...,16}{\coordinate (v\i) at ({90+360*\i/17}:1.35);\node[dot] at (v\i) {};}
\draw (v0)--(v1)--(v2)--(v3)--(v4)--(v5)--(v6)--(v7)--(v8)--(v9)--(v10)--(v11)--(v12)--(v13)--(v14)--(v15)--(v16)--(v0);
\node[root] at (v0) {};\node[root] at (v5) {};
\draw (v0)--(.4,1.95)--(.9,2.2);\node[dot] at (.4,1.95) {};\node[dot] at (.9,2.2) {};\node at (1.2,2.45) {$2$};
\draw (v5)--(-1.9,-.6)--(-2.5,-.6)--(-2.75,-.6);\node[dot] at (-1.9,-.6) {};\node[dot] at (-2.5,-.6) {};
\node at (-3.0,-.6) {$\cdots$};\draw (-3.25,-.6)--(-3.6,-.6);\node[dot] at (-3.6,-.6) {};
\node at (-2.8,-.1) {$s\ge1281$ odd};
\node at (0,0) {$C_{17}$};
\end{tikzpicture}
\caption[An odd cycle with a short even arm and a long odd arm]{The graph $A_{17,5;2,s}$ is uniformly prime for every odd $s\ge1281$ by Theorem~\ref{thm:all-longer-arm}. The case of a short even arm on an odd cycle did not follow from odd-accessibility on a uniformly prime tadpole, because its even-tail core is only labelable on odd starts.}
\label{fig:short-even-long-odd}
\end{figure}

\subsection{An explicit finite cutoff}

For an effective reduction we will need a numerical two-arm bound that holds independently of the ratio of the arms. This can be obtained from a short finite prime-gap check and an explicit prime interval theorem.

\begin{lemma}[An explicit prime interval]\label{lem:explicit-small-relative-prime}
For every real $x\ge3300$ there is a prime in $(x,126x/125]$.
\end{lemma}
\begin{proof}
For $x\ge4\cdot10^6$, Proposition 6.8 of Dusart~\cite{Dusart2010} gives a prime in $(x,x(1+1/(25\log^2x))]$, which lies in the required interval. For the finite remaining range, the sieve of Eratosthenes up to $4{,}020{,}000$ checks that every consecutive pair of primes $p,q$ with $3299\le p\le4{,}000{,}000$ satisfies $125q\le126p$, and checks that $3299$ is prime and that a next prime beyond $4{,}000{,}000$ is present. The code in \texttt{verify\_split\_extension.py} performs this exact finite check. For $x<4{,}000{,}000$ the previous prime is at least $3299$ and the next one lies at most $126x/125$.
\end{proof}

\begin{corollary}[Explicit independent two-arm lengths]\label{cor:explicit-two-arm}
The conclusions of Theorems~\ref{thm:two-arm-simultaneous} and~\ref{thm:two-arm-odd-roots} hold under the explicit bound
\[
 \min(s,t)\ge\max(3300,16M)
\]
without a restriction on their ratio.
\end{corollary}
\begin{proof}
Write $h=\min(s,t)$, $z=\max(s,t)$. First suppose $z\le35h$. Take $k=2\lfloor h/24\rfloor\ge274$. Then $2k\le h/6$, $N=M+h+z\le577h/16<(577/16)(12k+24)<2k^2<Q_k$. The lower bound for the near-prime range can be raised to $B=\max(M+2k,\lceil\sqrt N\rceil)\le11h/48$. Two applications of Nagura's theorem give the required near prime pair. The lower endpoint of the far-prime range is at most $z+11h/48$, at least $3300$, and its upper endpoint is at least $z+5h/6$. Two applications of Lemma~\ref{lem:explicit-small-relative-prime} suffice because
\[
 \left(\frac{126}{125}\right)^2\left(z+\frac{11h}{48}\right)
 <z+\frac{5h}{6}\qquad (z\le35h).
\]
The far primes exceed $\sqrt N$. Thus~\eqref{eq:two-arm-jumps} holds.

For $z>35h$ first add paths of lengths $h,z_0$, where $z_0\in\{h,h+1\}$ has the same parity as $z$. This preserves the root hypotheses and gives a uniformly prime graph of order at most $(33/16)h+1$ since $M\le h/16$. The even increment $z-z_0>34h-1$ exceeds $\max(193,16((33/16)h+1))$. Lengthen that path by Theorem~\ref{thm:general-long-pendant}.
\end{proof}

\begin{theorem}[Finite reduction at each cycle--stem size]\label{thm:finite-reduction-two-leaf}
Let $D$ be the cycle--stem size as in Theorem~\ref{thm:all-longer-arm}. Put
\[
 B(D)=\max\{3302,16(D+2)+2\},\qquad S(D)=64(D+B(D)).
\]
If a two-leaf unicyclic graph satisfies $\alpha(G)\ge\lceil |V(G)|/2\rceil$ but is not uniformly prime, its arm lengths, ordered $r\le s$, obey
\[
 r<B(D),\qquad s<S(D),\qquad |V(G)|<65(D+B(D)).
\]
Consequently, for every fixed $D$, the independence criterion for all such graphs is equivalent to finitely many instances in these explicit ranges. In particular every admissible graph with sufficiently large order relative to $D$ is uniformly prime.
\end{theorem}
\begin{proof}
The core reductions in Theorem~\ref{thm:balanced-two-leaf} use a uniformly prime core of order at most $D+2$ and two extended paths of lengths at least $r-2,s-2$ (up to interchanging the arms). When $r\ge B(D)$, the hypotheses of Corollary~\ref{cor:explicit-two-arm} are satisfied, proving uniform primality. Otherwise $r<B(D)$, and if $s\ge S(D)$ then $s\ge\max(1000,64(D+r+1))$, so Theorem~\ref{thm:all-longer-arm} applies. Thus any counterexample obeys the two inequalities, and their sum with $D$ gives the order bound.

For fixed $D$, the structural parameters consist of $m=D$ and $1\le d\le\lfloor m/2\rfloor$ for type $A$, or $3\le m\le D$ and $\ell=D-m$ for type $F$. They form a finite set. For every graph in the displayed ranges, testing all starting residues modulo $\prod_{p<N}p$ and all offset permutations is an exact finite decision procedure. No uniform bound independent of $D$ is asserted.
\end{proof}

\begin{corollary}[Asymptotic location of any counterexample]\label{cor:counterexample-location}
There is an absolute constant $C$ such that any counterexample to the two-leaf independence criterion has
\[
 r< D+CD^{0.525},\qquad s<\max(1000,64(D+r+1)).
\]
In particular $|V(G)|<130D+O(D^{0.525})$ as $D\to\infty$. Hence the criterion holds for all sufficiently large members of any family with $D=o(|V(G)|)$.
\end{corollary}
\begin{proof}
Use Theorems~\ref{thm:balanced-two-leaf} and~\ref{thm:all-longer-arm}. Since $r<D+O(D^{0.525})$, the second bound gives $s<128D+O(D^{0.525})$ for large $D$. Adding $D+r+s$ proves the asserted estimate. If $D$ remains bounded, Theorem~\ref{thm:finite-reduction-two-leaf} gives a uniform bound on the order of a counterexample, so the final assertion also covers bounded $D$.
\end{proof}

\begin{remark}
The finite reduction is at each prescribed cycle--stem size, not a finite list over all sizes. The reduction gives a bounded-arm range for each $D$.
\end{remark}

\subsection{Long legs of five-leaf trees}
The four-leaf theorem and the general pendant-path extension theorem also provide an independent reduction when one of the five legs dominates the order of the remaining tree.

\begin{corollary}[Dominating even legs]\label{cor:five-leaf-even-dominance}
Let $G$ be any tree with five leaves, and let a pendant leg from a branching vertex to a leaf have even length $s$. Write $M=|V(G)|-s$. If
\[
 s\ge\max\{193,16M\},
\]
then $G$ is uniformly prime. For sufficiently large $M$, the threshold can instead be taken as $M+C M^{0.525}$ with the absolute constant in Corollary~\ref{cor:long-pendant-prime-gap}.
\end{corollary}
\begin{proof}
Remove the leg, retaining its branch vertex. The remaining tree has four leaves: the removed branch has degree at least two afterwards, and no new leaf is formed. By Corollary~\ref{cor:four-leaf-complete} this core is uniformly prime. Apply Theorem~\ref{thm:general-long-pendant}, or its stated near-equal extension corollary, to the even leg.
\end{proof}

\begin{corollary}[Dominating middle legs of either parity]\label{cor:five-leaf-middle-dominance}
Let $T(d,e;r,s,u,v;\ell)$ be a three-branch tree, and put
\[
 M=r+s+u+v+d+e+1.
\]
If $\ell\ge\max\{193,16M\}$, this tree is uniformly prime, with no restrictions on connector lengths or on the parity of $\ell$. For sufficiently large $M$ the same conclusion holds for $\ell\ge M+C M^{0.525}$.
\end{corollary}
\begin{proof}
Remove the middle leg. The remaining core is the two-branch tree with connector length $d+e\ge2$ and order $M$, so it is uniformly prime. We verify the odd-accessibility condition needed for the arbitrary-parity extension at its specified connector vertex $B_0$.

On an interval beginning at $a$ place the internal connector consecutively between the two outer arm-path blocks, and use the universal branch graft outward at both ends, as in the proof of Theorem~\ref{thm:two-branch-complete}. This assigns $B_0$ the label $a+r+s+d$. Reflecting and interchanging the two sides gives another core labeling with its label $a+u+v+e$. The two offsets sum to $M-1$. If $M$ is even they have opposite parity, so on every interval at least one placement makes $B_0$ odd. If $M$ is odd they have the same parity, so one specified starting parity makes it odd on every interval of that parity. These are exactly the hypotheses in Theorem~\ref{thm:general-long-pendant} when $\ell$ is odd; for even $\ell$ no root condition is needed. The same root conditions apply in Corollary~\ref{cor:long-pendant-prime-gap}.
\end{proof}

\chapter{Long stems and two-ended cycle insertions}\label{nav:chap:cycle-insertion}

\section{Long stems and large cycle attachments}\label{nav:sec:long-stems}
The bound in Section~\ref{nav:sec:split-path} still leaves the cycle--stem size unbounded. We now treat stems as connecting paths rather than as part of a pendant-path core. The two endpoint components of such a path can be placed at opposite ends of the label interval. The arithmetic needed here differs from a one-ended extension: we must prescribe which extreme label terminates each of the two stem segments.

\subsection{Directed central paths and prime-power jumps}

\begin{lemma}[A prescribed extreme endpoint]\label{lem:directed-central-path}
Let $k\ge12$ be even, and suppose $Q_k>c-b$. Write $J=[b,c]$. Suppose $Q_k\nmid c$, and $y\in J$ satisfies
\[
 \min(y-b,c-y)\ge2k,\qquad Q_k\nmid y-1.
\]
If $y$ is even or $c$ is odd, there is a coprime Hamiltonian path of $J$ from $y$ to $b$. The reflected statement, with $b$ and $c$ exchanged and $y-1$ replaced by $y+1$, also holds.
\end{lemma}
\begin{proof}
There is at most one multiple $z$ of $Q_k$ in $J$. When $y,c$ have the same parity, choose an odd prime $p<k$ not dividing $y-1$, with $y+p-2\ne z$. Such a prime exists: if exactly one eligible prime before the latter exclusion were $p$ and $y+p-2=z$, then every other odd prime less than $k$ would divide both $y-1$ and $z$. Hence $Q_k/p$ would divide $p-1$, contrary to $Q_k>2k^2$ from~\eqref{eq:tadpole-primorial}. If there are two eligible primes, their proposed block starts are distinct, so at least one is not $z$.

Use the directed construction of Theorem~\ref{thm:central-even-path}: start with $y,\ldots,y+p-3$, traverse the even block $[y+p-2,c]$ along its special Hamiltonian cycle with the first boundary edge removed, from $y+p-2$ to $y+p-1$, and then jump to $y-1$ and descend consecutively to $b$. The even block has length at least $k$ and neither endpoint is divisible by $Q_k$, so the required special cycle exists. The jump has difference $p$ and is coprime.

The only remaining parity is $y$ even and $c$ odd. In the same construction replace $p$ by $d\in\{4,8\}$, chosen so that $y+d-2\ne z$. The block is again even and Hamiltonian; the jump has dyadic difference $d$ and odd endpoints. Reflection proves the other direction.
\end{proof}

\begin{lemma}[Two powers for each nonexceptional root]\label{lem:stem-power-jumps}
Let a full integer interval have order $N$, and let $k\ge12$ be even with $Q_k>N-1$. If $Q_k\nmid x$ for one of its labels, then for every integer $B\ge1$ there are two distinct odd prime powers $d_1,d_2\in[B,k^2B]$, each coprime to $x$. In particular, if all jumps of either sign with magnitude in this range lead from $x$ into a specified block at distance at least $2k$ from its endpoints, one may choose a jump for which the resulting $y$ has $Q_k\nmid y-1$ (or, as needed, $Q_k\nmid y+1$), provided that the corresponding neighboring labels belong to the full interval.
\end{lemma}
\begin{proof}
Some odd prime $p<k$ does not divide $x$. The least power of $p$ at least $B$, taking positive exponents, is at most $pB$; the next is at most $p^2B<k^2B$. Both are coprime to $x$. Their landing labels are distinct, as are their neighbors in the specified direction. At most one of these neighbors can be divisible by $Q_k$, giving the assertion.
\end{proof}

\subsection{The long-stem classification}

\begin{figure}[htbp]
\centering
\begin{tikzpicture}[font=\small,v/.style={circle,fill=black,inner sep=1.7pt}]
\foreach \i in {0,...,5}{\node[v] (v\i) at ({90+60*\i}:.78) {};}
\draw (v0)--(v1)--(v2)--(v3)--(v4)--(v5)--(v0);
\draw (v5)--(1.25,.38)--(1.65,.38);\node[v] at (1.25,.38) {};\node[v] at (1.65,.38) {};
\node[below] at (1.3,.26) {$e$};
\draw[fill=green!8] (2.1,0) rectangle (4.2,.8);
\draw[fill=orange!10] (4.22,0) rectangle (6.32,.8);
\node at (3.15,.56) {first half};\node at (5.27,.56) {second half};
\fill[blue!70!black] (3.4,.22) circle (2pt);\fill[blue!70!black] (5.0,.22) circle (2pt);
\fill (4.15,.22) circle (2pt);\fill (4.27,.22) circle (2pt);
\draw[very thick] (4.15,.22)--(4.27,.22);
\draw[->,blue!70!black,thick] (1.65,.4) to[bend left=20] node[above] {$p^j$} (3.4,.8);
\node[v,fill=blue!70!black] (w) at (7.0,.4) {};
\draw (w)--(7.6,.87)--(8.2,1.04)--(8.8,1.04);
\foreach \x/\y in {7.6/.87,8.2/1.04,8.8/1.04}{\node[v] at (\x,\y) {};}
\draw (w)--(7.6,-.13)--(8.2,-.30)--(8.8,-.30)--(9.4,-.30);
\foreach \x/\y in {7.6/-.13,8.2/-.30,8.8/-.30,9.4/-.30}{\node[v] at (\x,\y) {};}
\draw[->,blue!70!black,thick] (w) to[bend right=20] node[above] {$q^j$} (5.0,.8);
\node[below] at (0,-.95) {cycle core};
\node[below] at (7.9,-.65) {branch core};
\node[below] at (4.2,-.03) {consecutive joining edge};
\end{tikzpicture}
\caption[A long stem obtained from two endpoint cores]{The two halves of the internal stem are traversed from central labels jumped to from the cycle-core leaf and branch root, respectively. They terminate at the two adjacent middle labels. The depicted end structures are those of $F_{6,\ell;3,4}$; the stem blocks stand for paths, rather than complete subgraphs.}
\label{fig:long-stem-two-cores}
\end{figure}
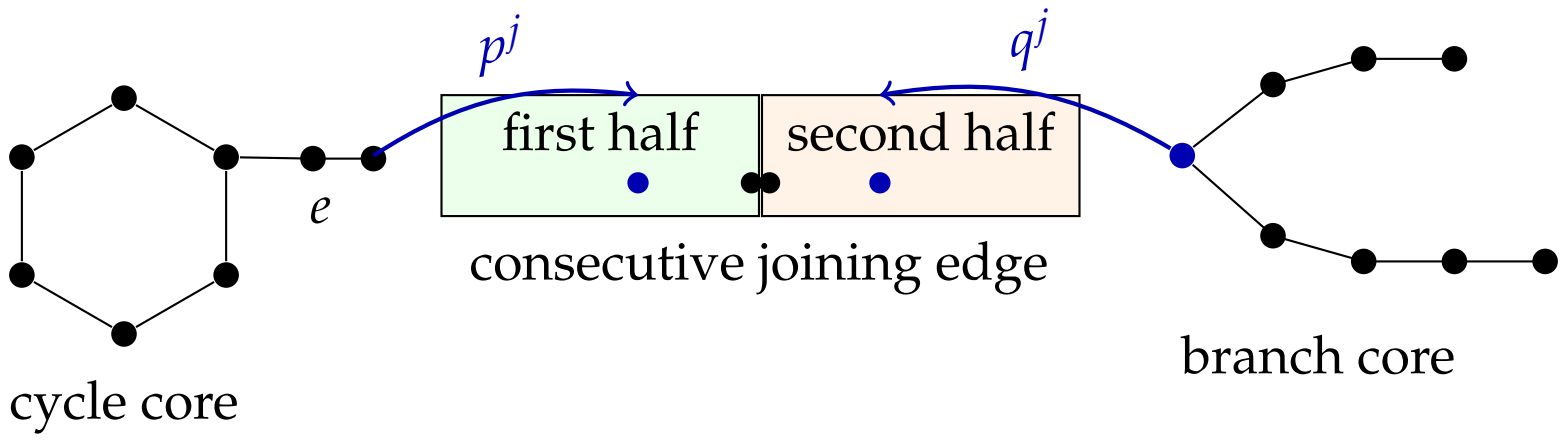

\begin{theorem}[Long stems for every cycle and arm parity]\label{thm:long-stem-all}
Let $F_{m,\ell;r,s}$ have $m\ge3$, $r,s\ge1$, and put
\[
 M=r+s+1,\quad t=\ell-1,\quad N=m+M+t,\quad D_0=m+M+6.
\]
Suppose there is an even integer $k\ge12$ satisfying
\begin{equation}\label{eq:stem-power-condition}
 Q_k>N-1,\qquad
 k^2(D_0+2k)\le\left\lfloor\frac{t-6}{2}\right\rfloor-2k.
\end{equation}
Then
\[
 \boxed{\quad F_{m,\ell;r,s}\text{ is uniformly prime}
 \ \Longleftrightarrow\ 
 \alpha(F_{m,\ell;r,s})\ge\left\lceil N/2\right\rceil .\quad}
\]
In particular this holds for every sufficiently long stem, with arbitrary cycle length and fixed arm lengths.
\end{theorem}
\begin{proof}
Necessity is Theorem~\ref{uni:thm:alpha}; assume the admissible parities of Proposition~\ref{prop:two-leaf-alpha}. In a full interval of order $N$, call its unique multiple of $Q_k$ exceptional, denoted by $z$ if it exists. All choices below are made in signed coordinates, where reflection means negating the labels and reversing their numerical order.

The two arms together with their branch vertex form a path $H$ on $M$ vertices. It admits the consecutive labeling in either direction, with branch label $a+r$ or $a+s$ when its block begins at $a$. On an odd-start interval of odd order $M$, the branch can receive any specified label: open a Hamiltonian cycle of the interval at an appropriate edge and assign the resulting path to $H$.

Put $B=D_0+2k$. Whenever a core of at most $D_0$ labels is adjacent to a block of length at least $\lfloor(t-6)/2\rfloor$, a jump into that block of magnitude in $[B,k^2B]$ lands at distance at least $2k$ from both endpoints by~\eqref{eq:stem-power-condition}. This remains true if a cycle of length $m$ separates the $M$-vertex core from the $t$-vertex block, because the total intervening core and cycle length is at most $D_0$, and the block is longer. All the jumps will be from nonexceptional root labels, so Lemma~\ref{lem:stem-power-jumps} supplies the direction-specific choice required in Lemma~\ref{lem:directed-central-path}.

\emph{Even cycle.} Place the branch core $H$ at an extreme end of the full interval, and the cycle with a short initial segment of its stem at the other end. We choose the side for $H$ as follows. If $z$ is an outer endpoint, put $H$ at that end. Otherwise place $H$ at an end such that its own block, together with the next label in the direction of the cycle, does not contain $z$; these two candidate sets are disjoint by~\eqref{eq:stem-power-condition}. In either case the extreme endpoint at the cycle side is not $z$, and the first label just outside $H$ is not $z$.

Write $a$ for the signed full start after orienting the cycle at the left end and $C=a+N-1$ for its last label. Use the rightward signed coordinates $[-C,-C+M-1]$ for $H$, so the adjacent outside label is $-C+M$. Choose a branch label $x$ in these coordinates which is odd if $-C+M$ is even. This is always possible: if $-C+M$ is odd, use any consecutive ordering; if it is even and $M$ is even, the arms have opposite parity and one consecutive ordering gives an odd branch; if it is even and $M$ is odd, the core starts odd and the Hamiltonian-cycle opening described above gives any odd label at the branch. In the last case choose an odd label different from the outer extreme if necessary (there are at least two odd labels). In the consecutive choices the branch is internal to the core. Thus the branch can always avoid the exceptional label $-z$ in these local coordinates, even when it is the outer extreme.

Reserve $e$ stem vertices in the cycle core, where the possible values of $e$ are $1,3,5$ if $a$ is even and $2,4,6$ if $a$ is odd. The adjacent outside label $b=a+m+e$ is always odd. First try the cycle on $[a,a+m-1]$. If this is Hamiltonian, assign its upper endpoint to the cycle attachment and follow with a consecutive path of $e$ labels, ending at $b-1$. Of the three choices of $e$, at most one has $b=z$ and at most one has $b-1=z$, so one choice avoids both.

If that cycle block fails, try the cycle on $[a+e,a+e+m-1]$ with the $e$ tail labels preceding it and running down to $a$ from the cycle. At least two of the three $e$ work. For $m=4$ the three starts are in distinct classes modulo three; for $m\ge6$ the two bad residues modulo $Q_m$ are $0,-(m-1)$, and no two of these three candidate starts, separated by two or four, can be both bad, since $Q_m>2m-1$. The cycle-core leaf is now $a\ne z$. Choose a successful $e$ for which $b\ne z$.

We have used $m+e$ labels at the left and $M$ at the right. Split the remaining $t-e$ consecutive labels into two consecutive blocks of lengths $\lfloor(t-e)/2\rfloor,\lceil(t-e)/2\rceil$. The outer endpoint of the first is the odd label $b$; the outer endpoint of the second, adjacent to the branch core, has the signed parity of $-C+M$. Both are nonexceptional. From each core leaf or branch, use an odd prime-power jump towards its adjacent block, choosing the central landing label as explained above. On the cycle side the outer endpoint is odd, so Lemma~\ref{lem:directed-central-path} allows either landing parity. On the branch side, if the outer endpoint is even we chose an odd branch label, so the odd jump lands at an even label; if that endpoint is odd there is no restriction. In each block use the lemma to terminate at its \emph{inner} endpoint. These two inner endpoints are consecutive and can be joined by an edge. The concatenation is a single stem between the original cycle and branch, of exactly $\ell$ edges. Figure~\ref{fig:long-stem-two-cores} displays the construction.

\emph{Odd cycle.} The branch core of $M$ labels is at the signed beginning of the full interval. Place the cycle of length $m$ immediately after it (the near cycle) or at the far end of the full interval (the far cycle). The remaining block of $t$ labels is used for the internal stem vertices; the cycle vertex next to this block receives the extreme cycle label adjacent to it. The path through the stem block must terminate at its endpoint adjacent to the cycle. Consequently the opposite endpoint, called $f$ in this paragraph, is the far endpoint in Lemma~\ref{lem:directed-central-path}. A near-cycle placement has $f=C$ (the full last label); a far-cycle placement has $f=a+M$ (the first label after the branch core). Each jump from the branch goes towards the stem block. We choose the layout so that the cycle starts odd, $x,f$ are nonexceptional, and $x$ is odd if $f$ is even.

If $\ell$ is odd, Theorem~\ref{thm:odd-stem-complete} already gives the assertion.

If $\ell$ is even and the arms have opposite parity, $N$ and $M$ are even. On the even-start orientation use the far cycle, with odd cycle start and $f=a+M$ even. On the odd-start orientation use the near cycle, with odd cycle start and $f=C$ even. In both cases the consecutive ordering of the branch core can supply an odd branch label. In original coordinates the two far endpoints are distinct ($a+M,a$, with $a$ the even full start), and the two proposed branch labels are distinct because the two core blocks are disjoint. Since the branch labels are odd and the far endpoints are even, a single exceptional label cannot invalidate both layouts: if it is odd only a branch choice can fail, while if it is even only a far-endpoint choice can fail.

If $\ell$ is even and both arms are odd, $N$ and $M$ are odd. For an even-start full interval, either orientation starts even and the near cycle begins odd; its far endpoint is the even full endpoint on the opposite side. The consecutive branch label is odd. For an odd-start full interval, either orientation starts odd, the far cycle ends odd, its far endpoint $a+M$ is even, and the odd-order odd-start branch core admits an odd branch label. In either parity the two layouts have distinct far endpoints and distinct branch labels in disjoint cores. Once again the even far endpoints and odd root labels ensure that at least one layout avoids $z$ in both places. These cases exhaust the admissible parities for odd cycles.

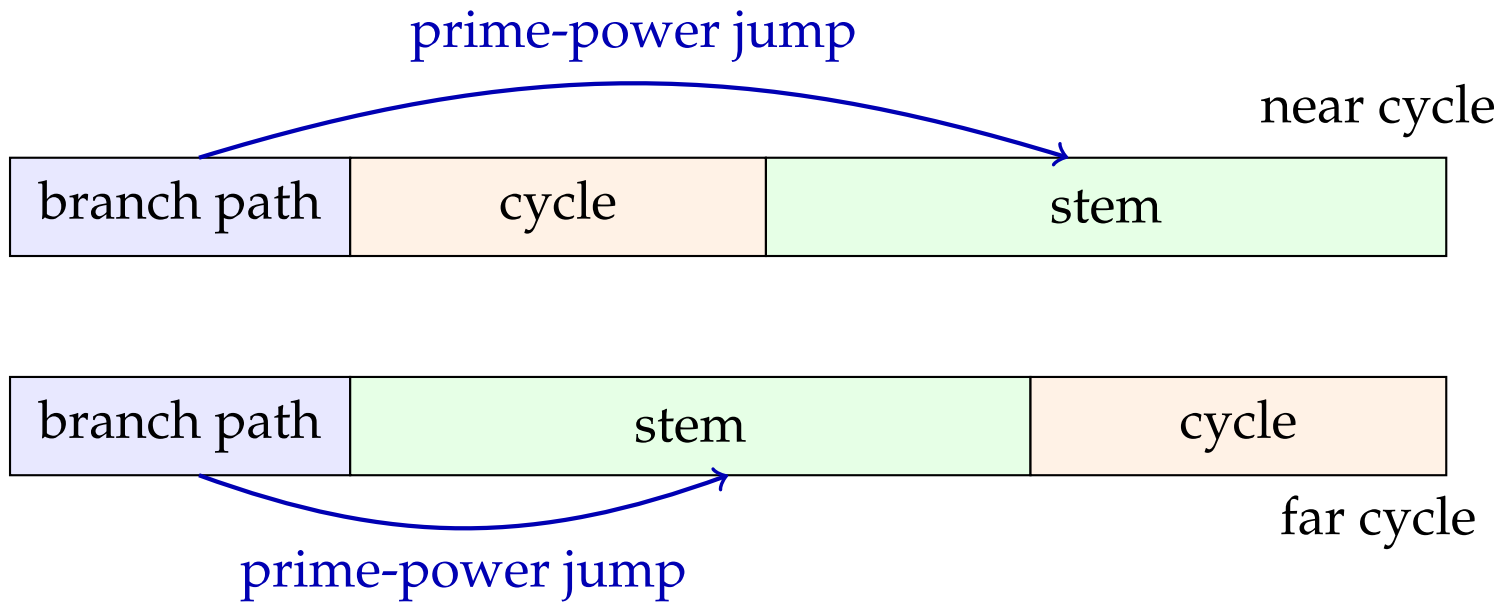
\begin{figure}[htbp]
\centering
\begin{tikzpicture}[font=\small]
\draw[fill=blue!9] (0,1.2) rectangle (2.25,1.85);
\draw[fill=orange!10] (2.25,1.2) rectangle (5,1.85);
\draw[fill=green!10] (5,1.2) rectangle (9.5,1.85);
\node at (1.125,1.525) {branch path};
\node at (3.625,1.525) {cycle};
\node at (7.25,1.525) {stem};
\draw[fill=blue!9] (0,-.25) rectangle (2.25,.4);
\draw[fill=green!10] (2.25,-.25) rectangle (6.75,.4);
\draw[fill=orange!10] (6.75,-.25) rectangle (9.5,.4);
\node at (1.125,.075) {branch path};
\node at (4.5,.075) {stem};
\node at (8.125,.075) {cycle};
\draw[->,blue!70!black,thick] (1.25,1.85) to[bend left=17] node[above] {prime-power jump} (7.0,1.85);
\draw[->,blue!70!black,thick] (1.25,-.25) to[bend right=20] node[below] {prime-power jump} (4.75,-.25);
\node[above] at (9.05,1.85) {near cycle};
\node[below] at (9.05,-.25) {far cycle};
\end{tikzpicture}
\caption[Near and far odd-cycle placements for a long stem]{The cycle occupies an odd-start block. The path through the stem labels starts centrally, at the prime-power jump from the branch, and finishes at the boundary consecutive to the cycle. This is one stem, not an extra pendant arm.}
\label{fig:long-stem-odd-layout}
\end{figure}

In every chosen layout the odd-start cycle is Hamiltonian; Lemmas~\ref{lem:stem-power-jumps} and~\ref{lem:directed-central-path} supply a stem path from the branch jump to the endpoint consecutive to the chosen cycle root. Its $t$ labels, plus its edges to the branch and cycle, give a stem of length $t+1=\ell$. The two arms are precisely the path $H$ with its specified branch. Figure~\ref{fig:long-stem-odd-layout} illustrates the near and far cycle placements.
\end{proof}

\begin{corollary}[Effective and asymptotic stem cutoffs]\label{cor:long-stem-cutoff}
With $D_0=m+r+s+7$, the conclusion of Theorem~\ref{thm:long-stem-all} holds if
\[
 \ell-1\ge \max\{64^4,(64D_0)^2\}.
\]
A second explicit sufficient bound is
\[
 \ell-1\ge 10^5D_0\bigl(\log(2D_0)\bigr)^2.
\]
For specific parameters the direct criterion~\eqref{eq:stem-power-condition} can be much smaller than the displayed explicit cutoff.
\end{corollary}
\begin{proof}
First note $Q_k>k^4$ for even $k\ge32$. Indeed $Q_{32}=100280245065>64^4$, and Bertrand's postulate supplies an odd prime strictly between $L$ and $2L$ for each $L=32\cdot2^j$, so $Q_{2L}>LQ_L\ge16Q_L$. Induction gives $Q_L>(2L)^4$, implying the desired inequality between successive dyadic $L$.

Write $t=\ell-1$, $U=t^{1/4}\ge64$, and take $k=2\lceil U\rceil$. The hypothesis implies $D_0\le U^2/64$, and $k\le(65/32)U$. Therefore $Q_k>k^4\ge16t>N-1$ and
\[
 k^2(D_0+2k)
 \le\left(\frac{65}{32}\right)^2
 \left(\frac{1}{64}+\frac{65}{16\cdot64}\right)t
 <\frac{t}{3}
 <\left\lfloor\frac{t-6}{2}\right\rfloor-2k .
\]
This proves the first explicit assertion. For the second use the explicit Chebyshev bound $\vartheta(x)\ge0.82x$ for $x\ge97$ of Eberl~\cite{Eberl2024}. Take
\[
 k=\max\{100,2\lceil\log(2N)\rceil\}.
\]
Then $\log Q_k=\vartheta(k-1)-\log 2\ge0.82(k-1)-\log 2>\log N$, since $N\ge3$ and $k\ge2\log(2N)$. Put $L=\log(2D_0)>3$ and $t_0=10^5D_0 L^2$. For $t\ge t_0$, we have $N\le2t$ and $k\le K(t):=\max\{100,2\log(4t)+2\}$. At $t_0$, the inequality $\log(4t_0)<13+3L<8L$ gives $K(t_0)\le34L$. Since $D_0\ge12$, we have $L/D_0<0.27$ and therefore $D_0+2K(t_0)<20D_0$. Hence
\[
 K(t_0)^2(D_0+2K(t_0))
 <23120D_0L^2<t_0/3 .
\]
The functions $K(t)^j/t$ for $1\le j\le3$ are decreasing for $t\ge t_0$ (on the logarithmic branch the logarithmic derivative with respect to $\log t$ is $2j/K(t)-1<0$). It follows that $k^2(D_0+2k)<t/3$ for all $t\ge t_0$. Also $(2K(t_0)+7/2)/t_0<1/6$, and the same monotonicity gives $\lfloor(t-6)/2\rfloor-2k>t/3$ throughout this range. This verifies~\eqref{eq:stem-power-condition} and proves the second explicit assertion.
\end{proof}

\subsection{Attaching a large cycle by one bridge}

\begin{theorem}[Cycle attachment with a flexible root]\label{thm:large-cycle-bridge}
Let $(H,v)$ be a rooted uniformly prime graph of order $M\ge3$. Join $v$ by one edge to a vertex of a disjoint cycle of length $m\ge\max(1000,16M)$. The resulting graph is uniformly prime under either of the following hypotheses:
\begin{enumerate}
\item $m$ is even, and on every signed interval of order $M$ the root can receive a label different from the first label of the interval;
\item $m,M$ are odd, and on every signed even-start interval of order $M$ the root can receive two distinct labels (not necessarily of the same parity).
\end{enumerate}
\end{theorem}
\begin{proof}
Write $N=m+M$. Two applications of Nagura's theorem to $\max\{25,M,\lceil\sqrt N\rceil\}$ give two odd primes $p_1,p_2$ in $[M,m)$, each exceeding $\sqrt N$; indeed the initial bound is at most $m/16$, and $m\ge1000$. From any label $x$ of the initial core of size $M$, each jump $x+p_i$ lands in the final block of size $m$. Call a label bad if divisible by both primes; at most one full-interval label is bad.

If $m$ is even, the two end blocks of length $m$ have four distinct endpoints, since $m>M+1$, and $Q_m>2m-1>N-1$. At least one is Hamiltonian. Use signed reflection as necessary to put the prospective cycle at the end. If both blocks are Hamiltonian, the corresponding two core blocks are disjoint, so at least one root label is not bad. If only the final cycle block is Hamiltonian, the non-Hamiltonian initial block has an endpoint divisible by $Q_m$ and hence by both $p_i$. This bad endpoint can only be outside the initial core or be the first label of it. The hypothesis supplies a root label different from that first label, and therefore not bad. In either situation choose a prime not dividing the root; rotate a Hamiltonian cycle of the final block to give its attachment vertex the jumped-to label.

If $m,M$ are odd, $N$ is even; orient the full interval to start even so the final cycle starts odd. The two distinct possible root labels in the core cannot both be divisible by $p_1>M-1$. Select the root coprime to $p_1$ and rotate the odd-start Hamiltonian cycle to meet it by this jump. This proves the second assertion.
\end{proof}

\begin{corollary}[A large cycle with a one-edge stem]\label{cor:large-cycle-fork}
For every fixed pair of positive arm lengths $r,s$, if $m\ge\max\{1000,16(r+s+1)\}$ then $F_{m,1;r,s}$ is uniformly prime exactly when it satisfies the independence condition.
\end{corollary}
\begin{proof}
Use the path consisting of the two arms and their branch as $H$, with its internal branch vertex as root. A consecutive labeling never gives it the first label, so the even-cycle result follows from Theorem~\ref{thm:large-cycle-bridge}(1). For odd $m$ admissibility requires that $r,s$ have the same parity, so $M=r+s+1$ is odd. If $r\ne s$, reversal of a consecutive labeling supplies two root labels on every interval. If $r=s\ge3$, the local five-label reversal of Lemma~\ref{lem:root-reversal} supplies the root flexibility instead. Theorem~\ref{thm:large-cycle-bridge}(2) applies. The two cases $r=s=1,2$ are already covered by Theorem~\ref{thm:odd-stem-complete}. Necessity is the usual independence obstruction.
\end{proof}

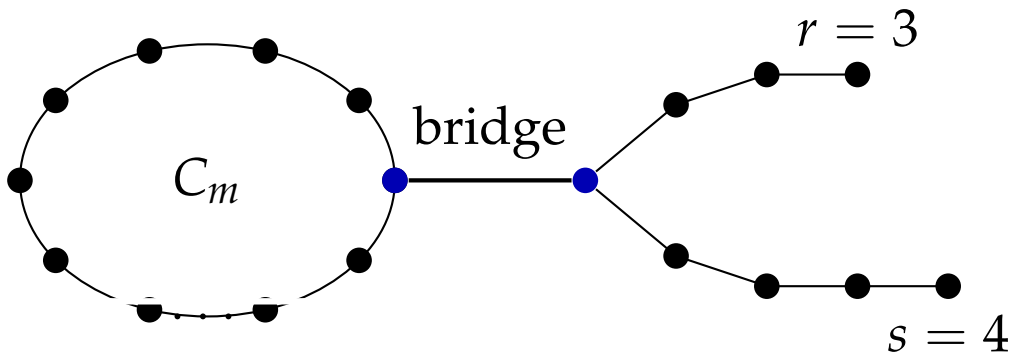
\begin{figure}[htbp]
\centering
\begin{tikzpicture}[font=\small,v/.style={circle,fill=black,inner sep=1.7pt}]
\draw (0,0) ellipse (1.24 and .9);
\foreach \i in {0,...,9}{\node[v] at ({1.24*cos(36*\i)},{.9*sin(36*\i)}) {};}
\draw[white,very thick] (-.8,-.8)--(.8,-.8);
\node at (0,-.91) {$\cdots$};
\node at (0,0) {$C_m$};
\node[v,fill=blue!70!black] (x) at (1.24,0) {};
\node[v,fill=blue!70!black] (w) at (2.5,0) {};
\draw[thick] (x)--(w) node[midway,above] {bridge};
\draw (w)--(3.1,.5)--(3.7,.7)--(4.3,.7);
\foreach \a/\b in {3.1/.5,3.7/.7,4.3/.7}{\node[v] at (\a,\b) {};}
\draw (w)--(3.1,-.5)--(3.7,-.7)--(4.3,-.7)--(4.9,-.7);
\foreach \a/\b in {3.1/-.5,3.7/-.7,4.3/-.7,4.9/-.7}{\node[v] at (\a,\b) {};}
\node[above] at (4.3,.75) {$r=3$};
\node[below] at (4.9,-.75) {$s=4$};
\end{tikzpicture}
\caption[A large even cycle joined to the branch of a path]{The family $F_{m,1;3,4}$ is uniformly prime for even $m\ge1000$ by Corollary~\ref{cor:large-cycle-fork}; the omitted intermediate vertices lie on the cycle.}
\label{fig:large-cycle-one-stem}
\end{figure}

\begin{corollary}[Large even cycles with arbitrary positive-stem forks]\label{cor:large-even-cycle-all-forks}
For every $\ell,r,s\ge1$ and even cycle length
\[
 m\ge\max\{1000,16(\ell+r+s)\},
\]
the graph $F_{m,\ell;r,s}$ is uniformly prime.
\end{corollary}
\begin{proof}
For $\ell=1$ use Corollary~\ref{cor:large-cycle-fork}. Otherwise the external tree has three positive leg lengths $\ell-1,r,s$ and its specified bridge root is a leaf. By Corollary~\ref{cor:tripod-upg}, it is UPG and that leaf can be assigned a label distinct from the first label on every signed interval. Apply Theorem~\ref{thm:large-cycle-bridge}(1) with $M=\ell+r+s$. This removes the equality or boundedness assumptions on the external legs for large even cycles.
\end{proof}

\begin{figure}[htbp]
\centering
\begin{tikzpicture}[font=\small,v/.style={circle,fill=black,inner sep=1.7pt}]
\draw (0,0) ellipse (1.25 and .9);
\foreach \i in {0,...,9}{\node[v] at ({1.25*cos(36*\i)},{.9*sin(36*\i)}) {};}
\draw[white,very thick] (-.8,-.8)--(.8,-.8);
\node at (0,-.91) {$\cdots$};\node at (0,0) {$C_m$};
\node[v,fill=blue!70!black] (a) at (1.25,0) {};
\node[v,fill=teal!70!black] (b) at (2,0) {};
\node[v] (c) at (2.6,0) {};\node[v] (d) at (3.2,0) {};
\node[v,fill=blue!70!black] (w) at (3.8,0) {};
\draw (a)--(b)--(c)--(d)--(w);
\node[above] at (2.8,.1) {$\ell=4$};
\draw (w)--(4.4,.5)--(5,.7)--(5.6,.7);
\foreach \x/\y in {4.4/.5,5/.7,5.6/.7}{\node[v] at (\x,\y) {};}
\node[v,fill=teal!70!black] at (5.6,.7) {};
\draw (w)--(4.4,-.5)--(5,-.7);
\foreach \x/\y in {4.4/-.5,5/-.7}{\node[v] at (\x,\y) {};}
\node[below] at (5.1,.68) {$r=3$};\node[below] at (4.7,-.75) {$s=2$};
\draw[<->,teal!70!black,thick] (2,.15) to[bend left=30] node[above] {equal-leg symmetry in $H$} (5.6,.88);
\end{tikzpicture}
\caption[A large cycle with two equal legs in its external tree]{For $F_{m,4;3,2}$ with $m\ge1000$, deleting the cycle leaves a tree with legs $3,3,2$. The teal tips can be exchanged by an automorphism of that tree, supplying the flexible root required to attach any sufficiently large cycle, of either parity.}
\label{fig:large-cycle-equal-legs}
\end{figure}
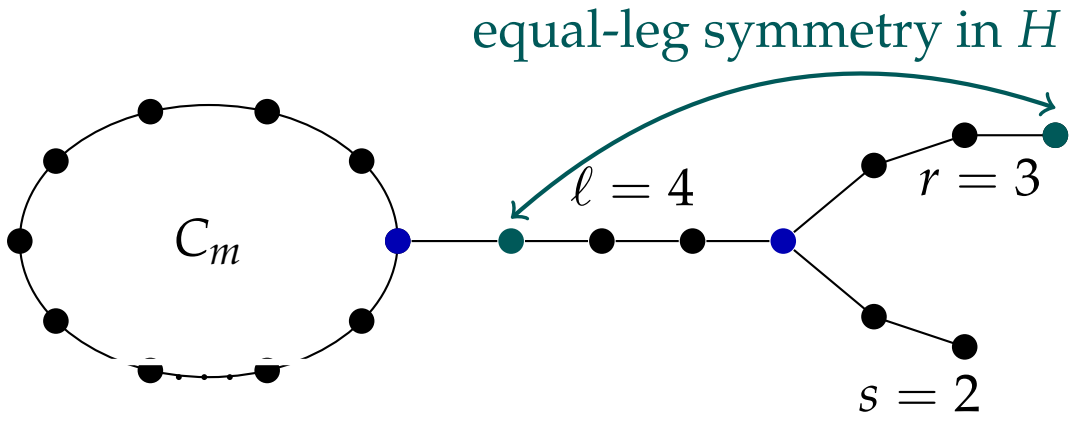

\begin{corollary}[A large cycle and equal legs in the external tree]\label{cor:large-cycle-equal-legs}
Suppose $\ell\ge2$, and after interchanging the arms let $r=\ell-1$. If $m\ge\max(1000,16(\ell+r+s))$, then $F_{m,\ell;r,s}$ is uniformly prime when $m$ is even, or when $m$ is odd and $s$ is even.
\end{corollary}
\begin{proof}
Remove the cycle, retaining the external tree $H$ of order $M=\ell+r+s=2r+s+1$. It has three legs of lengths $r,r,s$, with the new bridge root at the tip of one of the two equal legs. Corollary~\ref{cor:tripod-upg} makes $H$ uniformly prime without a diameter restriction. The automorphism interchanging the two legs of length $r$ supplies two distinct root labels on every interval; in particular one differs from the first label. For an even cycle apply Theorem~\ref{thm:large-cycle-bridge}(1). For an odd cycle with $s$ even, $M$ is odd and part 2 applies. Figure~\ref{fig:large-cycle-equal-legs} shows an example.
\end{proof}

Together with Theorem~\ref{thm:finite-reduction-two-leaf}, the new results give a finite stem search for each fixed cycle length and fixed pair of arms, as well as a finite cycle search for each fixed pair of arms and one-edge stem, and for the admissible equal-leg cases in Corollary~\ref{cor:large-cycle-equal-legs}. These bounds apply separately to the indicated parameters; the next section treats long arcs.

\section{Long cycle arcs and two-ended path insertion}\label{nav:sec:long-arcs}
A long stem joins two different components. A long cycle arc instead joins two specified vertices of an existing connected core. The remaining labels must therefore be traversed by a path which returns to the core, rather than by a pendant path. We treat both ends using the directed paths of Section~\ref{nav:sec:long-stems}, with unequal block sizes. This gives an extension result for arbitrary rooted graphs satisfying a parity-access condition, and a classification for every sufficiently long cycle arc in a two-leaf unicyclic graph.

\subsection{Shorter prime-power jumps}

\begin{lemma}[One power scale and exceptional-label avoidance]\label{lem:short-power-jumps}
Let a full integer interval of order $N$ and an even integer $k\ge12$ satisfy
\[
 Q_k>k(N-1).
\]
If $x$ is one of its labels with $Q_k\nmid x$, and $B\ge1$ is an integer, there is an odd prime power $d\in[B,kB]$ coprime to $x$. If all jumps of a specified sign and magnitudes in this range land centrally in a specified subinterval (at distance at least $2k$ from both endpoints), then the landing label $y$ can also be chosen with $Q_k\nmid y-1$, or with $Q_k\nmid y+1$, whichever is prescribed.
\end{lemma}
\begin{proof}
For each odd prime $p<k$ not dividing $x$, use the least positive power of $p$ at least $B$. Its value is at most $pB<kB$. If there is no multiple of $Q_k$ in the full interval, any of these powers works. Otherwise let $z$ be that unique multiple. There must be at least two eligible primes: if only $p$ were eligible, $Q_k/p$ would divide both $x$ and $z$, which is impossible since $x\ne z$ and $Q_k/p>N-1$. The powers from distinct primes are distinct, and their landing labels, shifted by the prescribed $1$ or $-1$, are distinct labels in the full interval. At most one of them is $z$. This proves the assertion.
\end{proof}

\begin{lemma}[An explicit primorial parameter]\label{lem:strong-primorial-k}
For $N\ge3$ take $k=\max\{100,2\lceil\log(2N)\rceil\}$. Then $Q_k>k(N-1)$.
\end{lemma}
\begin{proof}
Eberl's estimate $\vartheta(x)\ge0.82x$ for $x\ge97$~\cite{Eberl2024} gives $\log Q_k\ge0.82(k-1)-\log2$. Since $\log N\le k/2-\log2$, we have
\[
 \log Q_k-\log k-\log N\ge0.32k-0.82-\log k>0
\]
for $k\ge100$, as follows by checking $k=100$ and monotonicity. Thus $Q_k>kN$.
\end{proof}

\subsection{A two-ended insertion theorem}

\begin{definition}[Two-ended path insertion]\label{def:path-insertion}
For specified vertices $u,v$ of a graph $H$, an insertion with $t$ new internal vertices adjoins a path of length $t+1$ from $u$ to $v$, internally disjoint from $H$, without deleting any edge of $H$. For $u=v$, the insertion is a cycle of length $t+1$ meeting $H$ only at $u$, where $t\ge2$. The resulting graph has order $|V(H)|+t$.
\end{definition}

\begin{figure}[htbp]
\centering
\begin{tikzpicture}[font=\small]
\draw[fill=blue!9] (0,0) rectangle (2.2,1.1);
\draw[fill=green!10] (2.2,0) rectangle (5.0,1.1);
\draw[fill=orange!12] (5.0,0) rectangle (10.2,1.1);
\node at (1.1,.9) {core $H$};
\node at (3.6,.9) {near block $P$};
\node at (7.6,.9) {far block $S$};
\fill[blue!70!black] (.65,.35) circle (2.3pt) node[below] {$x$};
\fill[blue!70!black] (1.55,.35) circle (2.3pt) node[below] {$w$};
\fill (3.65,.35) circle (2pt) node[below] {$y$};
\fill (7.5,.35) circle (2pt) node[below] {$y'$};
\fill (4.92,.35) circle (2pt);\fill (5.08,.35) circle (2pt);
\draw[very thick] (4.92,.35)--(5.08,.35);
\draw[->,blue!70!black,thick] (.65,1.16) to[bend left=20] node[above] {$p^i$} (3.65,1.16);
\draw[->,blue!70!black,thick] (1.55,-.12) to[bend right=22] node[below] {$q^j$} (7.5,-.12);
\draw[->,teal!70!black,thick] (3.8,.35)--(4.75,.35);
\draw[->,teal!70!black,thick] (7.35,.35)--(5.25,.35);
\node[below] at (5,0) {joining edge};
\end{tikzpicture}
\caption[Unequal label blocks for a two-ended path]{The near and far root jumps enter central labels $y,y'$. Directed Hamiltonian paths finish at the inner endpoints of the two blocks; the edge joining these consecutive endpoints completes a single path returning to the core.}
\label{fig:arc-insertion-blocks}
\end{figure}
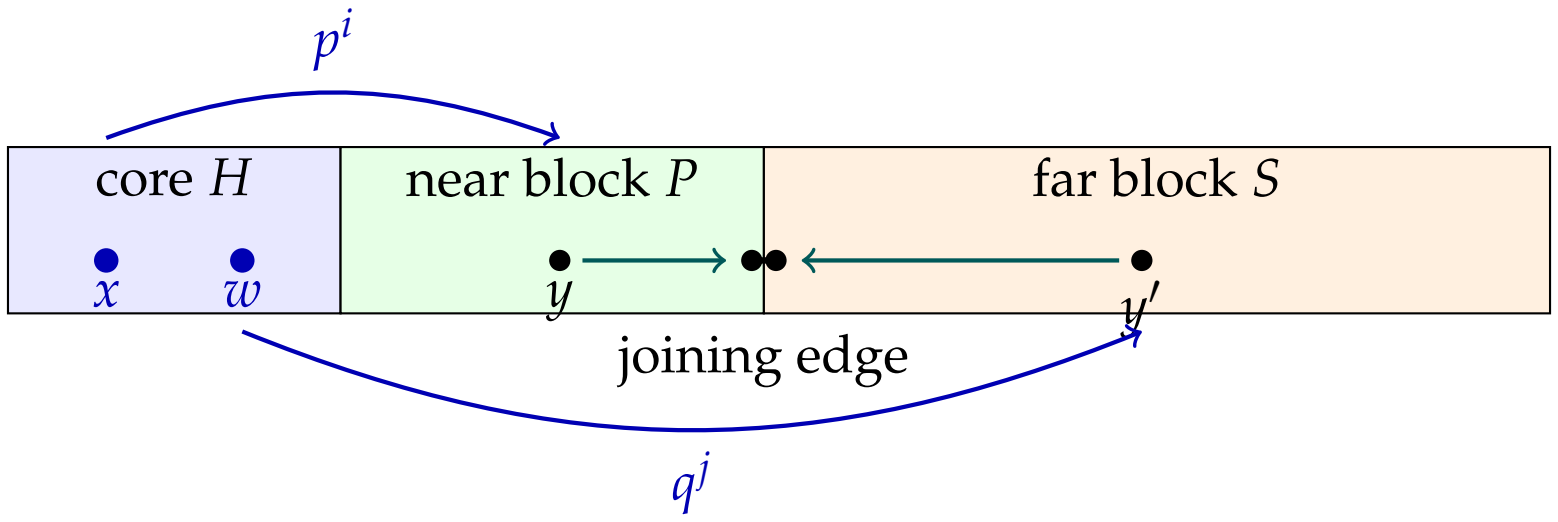

\begin{theorem}[Insertion of a sufficiently long path between two roots]\label{thm:two-ended-path-insertion}
Let $H$ have order $M\ge3$ with specified vertices $u,v$ (which may coincide). Adjoin a path with $t$ new internal vertices and endpoints $u,v$; when $u=v$ this means a cycle with $t+1$ edges meeting $H$ only at that vertex. Put $N=M+t$. Suppose some even $k\ge12$ satisfies
\begin{equation}\label{eq:arc-jump-condition}
 Q_k>k(N-1),\qquad t\ge k(k+1)(M+2k+2).
\end{equation}
Assume the following labeling condition for every signed interval $[a,a+M-1]$ lying wholly in the positive or wholly in the negative integers:
\begin{enumerate}
\item $H$ has a coprime labeling on that interval, with at least as many odd labels at the two specified vertices, counted with multiplicity, as there are even integers among the two labels $a+M,a+N-1$;
\item if $Q_k\mid a$, such a labeling can be chosen with neither root receiving $a$.
\end{enumerate}
Then the enlarged graph is uniformly prime.
\end{theorem}
\begin{proof}
In each full interval there is at most one multiple $z$ of $Q_k$. By signed reflection put $H$ at the first $M$ labels, in such a way that $a+M$ and $C=a+N-1$ are nonexceptional and that both root labels are nonexceptional. To see that this is possible, first consider the full positive interval $[a_0,C_0]$. The two candidate cores, together with their adjacent labels in the remaining block, are $[a_0,a_0+M]$ and $[C_0-M,C_0]$. They are disjoint because $t>M+1$. If $z$ is an interior label, choose the core whose enlarged interval avoids $z$; the opposite extreme of the full interval does not equal $z$ either. If $z$ is a full extreme, choose the core at that end, reflecting if appropriate. Now its first label is exceptional, and condition 2 ensures that neither root receives it. If no exceptional label exists either orientation is possible.

Write $b=a+M$ and set $B=M+2k$ and $h=kB+2k$. The remaining labels form the near and far blocks
\[
 P=[b,b+h-1],\qquad S=[b+h,C].
\]
Choose which root, labeled $x$, is to meet $P$ and which, labeled $w$, is to meet $S$, so that $x$ is odd if $b$ is even and $w$ is odd if $C$ is even. This is precisely the first labeling condition; if $u=v$, the repeated root label is used for both jumps.

By Lemma~\ref{lem:short-power-jumps} there is an odd prime-power jump of size in $[B,kB]$ from $x$ to a central label $y$ of $P$ with $Q_k\nmid y+1$. The central margins follow since $B=M+2k$ and $h=kB+2k$. Use the reflected form of Lemma~\ref{lem:directed-central-path} to traverse $P$ from $y$ to its upper endpoint. Its far endpoint $b$ is nonexceptional, and if $b$ is even then $x$ is odd, so $y$ is even.

Likewise the far-root jump range is $[B+h,k(B+h)]$. All these jumps from the core land centrally in $S$, because
\[
 k(B+h)+2k=k(k+1)(M+2k+2)\le t.
\]
Choose a coprime jump from $w$ with landing label $y'$ satisfying $Q_k\nmid y'-1$. As $C$ is nonexceptional, and $y'$ is even if $C$ is even, Lemma~\ref{lem:directed-central-path} traverses $S$ from $y'$ to its lower endpoint. The two inner endpoints $b+h-1,b+h$ are consecutive. Join them, reverse the second path, and concatenate the two jumps and paths to obtain the required $u$--$v$ path (or cycle). Its internal vertices use every remaining label exactly once. Figure~\ref{fig:arc-insertion-blocks} shows the label-block construction.
\end{proof}

\begin{corollary}[Long even subdivisions with flexible endpoints]\label{cor:long-edge-subdivision}
Let $H$ be uniformly prime of order $M\ge3$ with a specified edge $uv$. Suppose that on every signed interval of order $M$ there is a coprime labeling in which neither $u$ nor $v$ receives its first label. For every sufficiently large even $t$, the graph obtained by subdividing $uv$ with $t$ new vertices is uniformly prime. The explicit conditions~\eqref{eq:arc-jump-condition} suffice.
\end{corollary}
\begin{proof}
When $t$ is even, the two labels $a+M,a+N-1$ have opposite parities. In every labeling of the original edge at least one root label is odd. Apply Theorem~\ref{thm:two-ended-path-insertion}, then delete the old edge $uv$. The existence of $k$ for every sufficiently large $t$ follows from Lemma~\ref{lem:strong-primorial-k} and the fact that the second bound in~\eqref{eq:arc-jump-condition} is $O(M(\log t)^2+(\log t)^3)$ for fixed $M$.
\end{proof}

\begin{corollary}[An explicit insertion cutoff]\label{cor:arc-cutoff}
For every $M\ge3$, conditions~\eqref{eq:arc-jump-condition} are satisfied by some even $k\ge12$ whenever
\[
 t\ge 3\cdot10^5 M\bigl(\log(2M)\bigr)^2.
\]
\end{corollary}
\begin{proof}
Take $k$ from Lemma~\ref{lem:strong-primorial-k}. Put $L=\log(2M)$ and $t_0=3\cdot10^5ML^2$. We have $L\ge\log6$, $L/M<0.6$ and $N\le2t$ when $t\ge t_0$. Thus $k\le K(t):=\max\{100,2\log(4t)+2\}$. At $t_0$,
\[
 \log(4t_0)<14+3L<11L,
 \qquad K(t_0)\le56L.
\]
It follows that $K(t_0)+1<57L$ and $M+2K(t_0)+2<69M$. Consequently
\[
 K(t_0)(K(t_0)+1)(M+2K(t_0)+2)
 < 220248 ML^2<t_0.
\]
The functions $K(t)^j/t$ for $1\le j\le3$ are decreasing on $[t_0,\infty)$: this is immediate on the constant branch, and on the logarithmic branch the logarithmic derivative with respect to $\log t$ is $2j/K(t)-1<0$. Expanding the second expression in~\eqref{eq:arc-jump-condition} as a polynomial in $k$ with nonnegative coefficients proves the assertion for every $t\ge t_0$.
\end{proof}

\begin{corollary}[Practical elementary cutoffs]\label{cor:arc-elementary-cutoff}
Set $T_j(M)=j(j+1)(M+2j+2)$ for even $j$. Conditions~\eqref{eq:arc-jump-condition} hold throughout $t\ge T_{k_0}(M)$ if $k_0\ge32$ is even and $2M\le k_0^2$. In particular, for every $3\le M\le300$ they hold throughout
\[
 \boxed{\ t\ge420(M+42).\ }
\]
\end{corollary}
\begin{proof}
We first have $Q_j>j^5$ for all even $j\ge32$. Indeed $Q_{32}=100280245065>64^5$; for $L=32\cdot2^i$ Bertrand's theorem gives $Q_{2L}>LQ_L\ge32Q_L$. Induction yields $Q_L>(2L)^5$, which gives the claimed bound between successive dyadic values.

For even $j\ge32$ and $2M\le j^2$, we have $(j+2)(j+3)<5j^2/4$ and $2j+6<j^2/8$, so $T_{j+2}(M)<25j^4/32$. In particular
\begin{equation}\label{eq:arc-overlap}
 Q_j>j\bigl(T_{j+2}(M)+M-1\bigr).
\end{equation}
If $M\le300$, the same inequality holds for $j=20,22,24,26,28,30$ by the following exact integer values, where the last column is its right side at $M=300$:
\[
\begin{array}{r|r|r}
j & Q_j & j(T_{j+2}(300)+299)\\\hline
20&4849845&3507500\\
22&4849845&4626578\\
24&111546435&5971368\\
26&111546435&7565870\\
28&111546435&9434852\\
30&3234846615&11603850
\end{array}
\]
For $j\ge32$, $2M\le j^2$ holds automatically in this range of $M$. Now choose the largest even $j\ge k_0$ with $T_j(M)\le t$, or the largest $j\ge20$ in the case $M\le300$. Such a $j$ exists because $T_j$ is increasing and unbounded. Then $t<T_{j+2}(M)$, and~\eqref{eq:arc-overlap} gives $Q_j>j(M+t-1)$, establishing both conditions. The computations of the table are included in \texttt{verify\_long\_arcs.py}.
\end{proof}

\subsection{Parity access on the path left by a deleted cycle arc}

\begin{figure}[htbp]
\centering
\begin{tikzpicture}[n/.style={circle,draw,fill=white,inner sep=2pt,font=\small,minimum size=6mm}]
\foreach \x/\i in {0/6,1/7,2/8,3/9,4/10,5/11,6/12,7/13,8/17,9/16,10/15,11/14}{
\node[n] (v\x) at ({.82*\x},0) {\i};}
\foreach \x in {0,...,10}{\pgfmathtruncatemacro{\y}{\x+1}\draw (v\x)--(v\y);}
\node[n,fill=blue!13] at (v7) {13};\node[n,fill=blue!13] at (v8) {17};
\draw[blue!70!black,very thick] (v7)--(v8);
\node[above,font=\small] at (6.15,.25) {odd--odd join};
\node[below,font=\small] at (2.87,-.24) {$u=8$};\node[below,font=\small] at (7.79,-.24) {$v=4$};
\end{tikzpicture}
\caption[Prescribing an odd--odd join in an even interval]{The interval $[6,17]$ labels a path with an alternating eight-vertex part and an alternating four-vertex part, joined by the edge $13$--$17$. These two odd labels can be the two distinct cycle roots when their short arc is one edge.}
\label{fig:even-core-odd-join}
\end{figure}
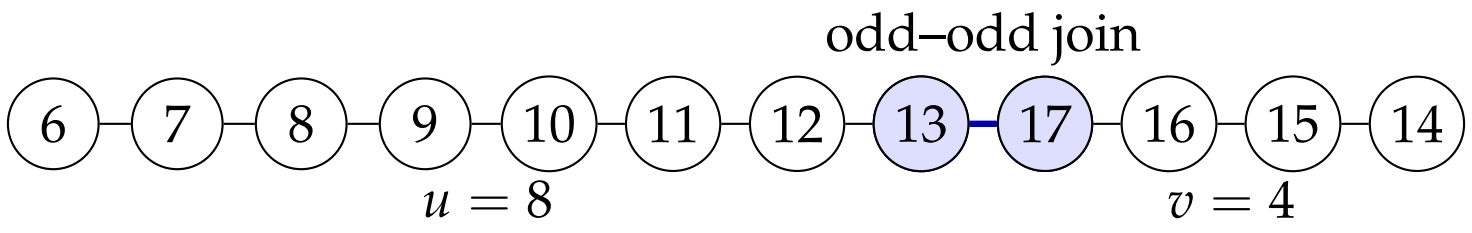

\begin{lemma}[An odd--odd edge at any even-block join]\label{lem:even-core-two-odd}
Every even-start interval of even length $M=u+v$, with $u,v\ge2$ both even, admits a coprime labeling of a path in which the first $u$ and last $v$ vertices alternate in parity, their joining edge has two odd labels, and both leaves have even labels.
\end{lemma}
\begin{proof}
Let $h=\max(u,v)$ and $l=\min(u,v)$. If $h=2$, the two consecutive pairs can be joined by the odd--odd edge of difference two. Otherwise at least one end block of size $h$ is Hamiltonian. For $h\ge6$, the four endpoints of the two end blocks are distinct (both $h,l$ are even), and $Q_h>2h-1\ge M-1$; at most one endpoint is divisible by $Q_h$. For $h=4$, the starts differ by $l=2$ or $4$, so they cannot both be multiples of three.

If the Hamiltonian block is uppermost, label the lower short block consecutively from its even start to its odd end $x$. The upper block starts at $x+1$ even, so open its cycle at $x+2$ odd; the difference-two edge joins the blocks, and the path in the upper block ends even by alternation. If the Hamiltonian block is lowermost, label the upper short block in decreasing order from its odd last label $C$. The differences $C-x$ for odd labels $x$ of the lower block include all even integers from $l$ to $h+l-2$. There is a power of two in this range: the least power of two at least $l$ is at most $2l-2\le h+l-2$. Open the lower cycle to end at the corresponding odd label $x$ and join it to $C$. In either construction the two blocks are alternating paths, with their even ends outward. Assign the block of size $u$ to the first part of the specified graph path and the block of size $v$ to its second part, reversing the constructed path if necessary. Figure~\ref{fig:even-core-odd-join} illustrates the second layout.
\end{proof}

\begin{lemma}[Two odd internal roots on an odd-start path]\label{lem:odd-core-two-odd}
Let $M=r+d+s+1$ be odd, with $r,d,s\ge1$, and let a path of order $M$ have roots at positions $r,r+d$, counting from zero. On every odd-start interval of order $M$ it has a coprime labeling with both roots odd. Moreover, if the first label $a$ is divisible by $Q_k$ for some even $k\ge12$ with $Q_k>M-1$, the roots can both avoid $a$.
\end{lemma}
\begin{proof}
On an odd-start interval of odd order there is a Hamiltonian cycle, and its parity pattern has exactly one odd--odd edge, all other edges alternating. If $d$ is even, an alternating segment of $d$ edges can have two odd endpoints; if $d$ is odd, start with the odd--odd edge and follow $d-1$ alternating edges. In each case open the Hamiltonian cycle at a position outside that segment so its endpoints occupy the prescribed positions $r,r+d$ of the path (there are $r$ vertices before and $s$ after the selected segment).

Now impose the exceptional-first-label condition. If $d$ is even, the block $[a+1,a+M-1]$ of even length $M-1\ge4$ is Hamiltonian. When $M-1\ge k$, neither endpoint is divisible by $Q_k$; when $6\le M-1<k$, the endpoints differ from $a$ by $1$ and $M-1$, both smaller than $Q_{M-1}$, which divides $a$; for $M-1=4$, neither offset $1,4$ is divisible by three. Insert $a$ into the first boundary edge of a special Hamiltonian cycle on this even block. The unique odd--odd edge in the resulting cycle is incident to $a$. Delete this edge temporarily to see an alternating path of length $M-1$ from $a$ to the other odd endpoint. In this path the vertices at positions $2,2+d$ are odd and distinct from $a$ since $d\le M-3$. Their intervening segment can be placed at the two prescribed root positions by opening the cycle as above.

If $d$ is odd, $r,s$ have opposite parity; reverse the path if necessary so $r$ is even and $s$ odd. Split after the first root into blocks of sizes $P=r+1$ (odd, at least three) and $T=d+s$ (even, at least two). If the second block is Hamiltonian, or $T=2$, label the first block increasingly from $a$ to $a+r$, and traverse the second block from its second label $a+r+2$ odd, alternating to its end. The joining edge has difference two. In the second path the other root is at offset $d-1$ even, so both roots are odd and neither is $a$.

If the second block is non-Hamiltonian and $P\ge T$, label it decreasingly from its last odd label $C$. In the first block select an odd $x$ with difference $C-x$ equal to the least power of two at least $T$. Such a power is at most $2T-2<M-1$ since $P\ge T+1$; hence $x$ lies in the first block and differs from $a$. Open a Hamiltonian cycle of the odd first block to end at $x$, and join to the second block. Again the roots are odd.

It remains that $T>P$ and the second block is non-Hamiltonian. If $T\ge k$ the latter is impossible by uniqueness of the multiple of $Q_k$. If $6\le T<k$, then $Q_T\mid a$ and the two endpoints differ from $a$ by positive offsets less than $2T-1<Q_T$, again impossible. The only remaining size is $T=4$, $P=3$, with $(r,d,s)=(2,1,3)$ or $(2,3,1)$. Use respectively the offset orders
\[
 (0,1,2,6,5,4,3),\qquad (0,1,2,3,4,6,5).
\]
All differences are one or powers of two between odd labels, and the indicated roots are odd and avoid offset zero. This proves the lemma.
\end{proof}

\subsection{Classification of sufficiently long cycle arcs}

\begin{theorem}[Long arcs with distinct cycle roots]\label{thm:long-cycle-arc}
For $A_{m,d;r,s}$ let
\[
 M=d+r+s+1,\qquad t=m-d-1,\qquad N=m+r+s,
\]
where $1\le d\le m/2$. If conditions~\eqref{eq:arc-jump-condition} hold, then
\[
 \boxed{\quad A_{m,d;r,s}\text{ is uniformly prime}
 \quad\Longleftrightarrow\quad
 \alpha(A_{m,d;r,s})\ge\left\lceil N/2\right\rceil .\quad}
\]
In particular, for every fixed short arc length and pair of arm lengths, the classification holds for all sufficiently large cycle lengths. A sufficient bound is
\[
 m-d-1\ge3\cdot10^5(d+r+s+1)\bigl(\log(2(d+r+s+1))\bigr)^2.
\]
\end{theorem}
\begin{proof}
Necessity is Theorem~\ref{uni:thm:alpha}. Assume the admissible parities from Proposition~\ref{prop:two-leaf-alpha}, namely $m$ even or at least one of $r,s$ odd. Delete the $t$ internal vertices of the longer cycle arc. The remaining core is a path of order $M$ with roots at positions $r$ and $r+d$. We verify the hypotheses of Theorem~\ref{thm:two-ended-path-insertion} for this path.

When $t$ is even, the two prospective far endpoints $a+M$ and $a+N-1$ have opposite parity, so only one odd root is required. If $d$ is odd, a consecutive labeling has opposite root parities. If $d$ is even and $M$ is even, reversing the consecutive labeling reverses both root parities, so both can be odd. If $d$ is even and $M$ is odd, the two arms have the same parity. In this case $m=d+t+1$ is odd, so admissibility forces both arms to be odd. For an even-start interval the consecutive root labels are odd. For an odd-start interval the odd-order coprimality graph has a Hamiltonian cycle. Rotate and open it so that the first root is odd; there are $(M+1)/2\ge3$ rotations with this property, and at most two of them put the first label $a$ at either root. Thus even if $a$ is exceptional one can meet the required parity while avoiding it. All consecutive choices have internal roots automatically distinct from the first label.

When $t$ is odd, the two prospective far endpoints have the same parity. If both are odd, no odd root is required and a consecutive labeling suffices. If both are even, both roots must be odd. For $M$ odd the core starts odd, and Lemma~\ref{lem:odd-core-two-odd} supplies the required labels, including avoidance of the first label if exceptional. For $M$ even the core starts even. If $d$ is even, $r,s$ have opposite parity, and reversal of a consecutive labeling makes both roots odd. If $d$ is odd, $m=d+t+1$ is odd and $r,s$ have the same parity, so both must be odd by admissibility. Split the core after the first root, into two parts of orders $r+1$ and $d+s$, both even. Lemma~\ref{lem:even-core-two-odd} supplies alternating paths in the parts with their joining edge odd--odd. The first root is the odd joining endpoint in the first part, and the second root lies $d-1$ (even) edges along the second part, hence is odd. The first label of the even-start interval is even, so neither root receives it.

All requirements are satisfied for either signed orientation, and insertion of the new path between the roots recovers the original longer arc of length $t+1$. The explicit bound follows from Corollary~\ref{cor:arc-cutoff}.
\end{proof}

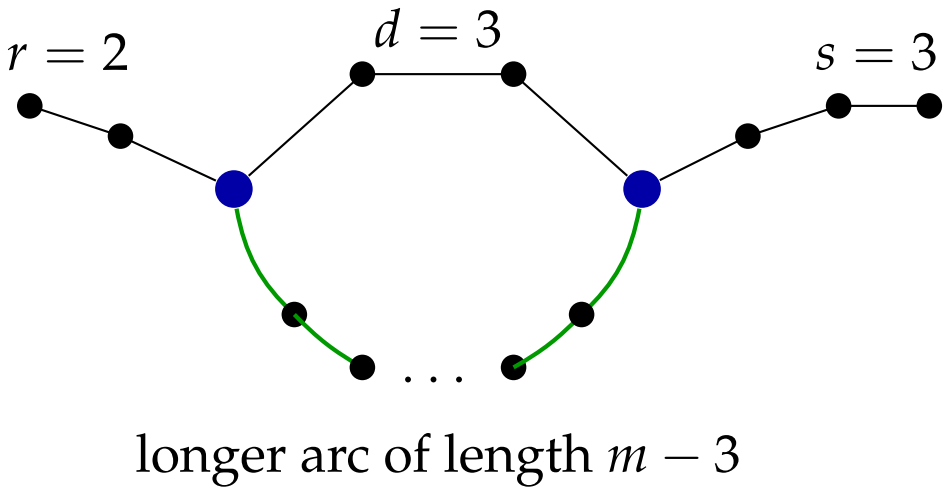
\begin{figure}[htbp]
\centering
\begin{tikzpicture}[dot/.style={circle,fill=black,inner sep=1.7pt},font=\small,root/.style={circle,fill=blue!65!black,inner sep=2.5pt}]
\node[root] (u) at (-1.35,0) {};\node[root] (v) at (1.35,0) {};
\draw (u)--(-.5,.76)--(.5,.76)--(v);
\node[dot] at (-.5,.76) {};\node[dot] at (.5,.76) {};
\draw[green!60!black,thick] (u) to[bend right=18] (-.95,-.83);
\node[dot] at (-.95,-.83) {};
\draw[green!60!black,thick] (-.95,-.83) to[bend right=8] (-.5,-1.18);
\node[dot] at (-.5,-1.18) {};
\node at (0,-1.27) {$\cdots$};
\node[dot] at (.5,-1.18) {};
\draw[green!60!black,thick] (.5,-1.18) to[bend right=8] (.95,-.83);
\draw[green!60!black,thick] (.95,-.83) to[bend right=18] (v);
\node[dot] at (.95,-.83) {};
\draw (u)--(-2.1,.35)--(-2.7,.55);
\node[dot] at (-2.1,.35) {};\node[dot] at (-2.7,.55) {};
\draw (v)--(2.05,.35)--(2.65,.55)--(3.25,.55);
\node[dot] at (2.05,.35) {};\node[dot] at (2.65,.55) {};\node[dot] at (3.25,.55) {};
\node[above] at (0,.8) {$d=3$};\node[above] at (-2.45,.65) {$r=2$};\node[above] at (2.9,.65) {$s=3$};
\node[below] at (0,-1.48) {longer arc of length $m-3$};
\end{tikzpicture}
\caption[A long arc between two distinct roots]{In $A_{m,3;2,3}$ the black edges form a path of order nine once the internal vertices of the green arc are removed. Theorem~\ref{thm:long-cycle-arc} together with Corollary~\ref{cor:arc-elementary-cutoff} proves uniform primality for every $m\ge21424$, by reinserting that arc.}
\label{fig:long-arc-distinct-roots}
\end{figure}

\begin{corollary}[Large cycles at a common root]\label{cor:long-cycle-common-root}
For $F_{m,0;r,s}$, put $M=r+s+1$ and $t=m-1$. Under~\eqref{eq:arc-jump-condition}, the graph is uniformly prime if and only if $m$ is even or at least one of $r,s$ is odd. In particular, for every fixed pair of arm lengths the independence criterion classifies all sufficiently large cycles at a common root, with the explicit sufficient bound $m-1\ge3\cdot10^5 M(\log(2M))^2$.
\end{corollary}
\begin{proof}
The core is the path of order $M$ formed by the two arms and their common root. Use that root twice in Theorem~\ref{thm:two-ended-path-insertion}. The only parity requirement is that the root be odd if either of the two prospective far endpoints is even. If $M$ is even, the arms have opposite parity and the two consecutive path directions supply opposite root parities, so choose odd. If $M$ is odd and the core starts odd, its coprimality graph is Hamiltonian, and at least two odd labels are available at the root by rotation and opening; either can be chosen to differ from the first label. If $M$ is odd and the core starts even, then $a+M$ is odd. When $t$ is odd the other endpoint is odd too, so no parity requirement remains. When $t$ is even, the cycle length $m=t+1$ is odd; the arms are of the same parity and admissibility forces them both odd, so the consecutive branch label is odd. Every consecutive path direction also avoids the first label at the internal root. The insertion therefore forms the required cycle in all admissible cases, and Proposition~\ref{prop:two-leaf-alpha} gives necessity.
\end{proof}

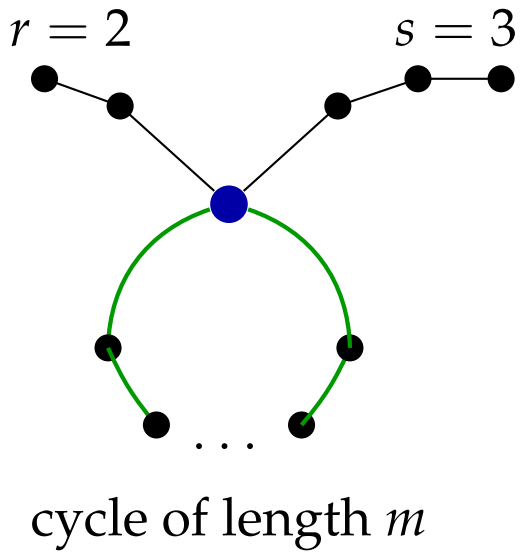
\begin{figure}[htbp]
\centering
\begin{tikzpicture}[dot/.style={circle,fill=black,inner sep=1.8pt},font=\small]
\node[dot,fill=blue!65!black,inner sep=2.5pt] (u) at (0,0) {};
\draw (u)--(-.72,.65)--(-1.22,.83);\node[dot] at (-.72,.65) {};\node[dot] at (-1.22,.83) {};
\draw (u)--(.72,.65)--(1.25,.83)--(1.8,.83);
\node[dot] at (.72,.65) {};\node[dot] at (1.25,.83) {};\node[dot] at (1.8,.83) {};
\draw[green!60!black,thick] (u) to[bend right=35] (-.8,-.95);
\node[dot] at (-.8,-.95) {};
\draw[green!60!black,thick] (-.8,-.95) to[bend right=8] (-.48,-1.46);
\node[dot] at (-.48,-1.46) {};
\node at (0,-1.61) {$\cdots$};
\node[dot] at (.48,-1.46) {};
\draw[green!60!black,thick] (.48,-1.46) to[bend right=8] (.8,-.95);
\node[dot] at (.8,-.95) {};
\draw[green!60!black,thick] (.8,-.95) to[bend right=35] (u);
\node[above] at (-1.05,.91) {$r=2$};\node[above] at (1.5,.91) {$s=3$};
\node[below] at (0,-1.8) {cycle of length $m$};
\end{tikzpicture}
\caption[A long cycle attached at a common root]{The family $F_{m,0;2,3}$ is uniformly prime for every $m\ge20161$ of either parity. The green cycle is inserted by the two-ended theorem with coincident roots.}
\label{fig:long-cycle-common-root}
\end{figure}

\subsection{A sharper bound for long stems}

The stronger primorial hypothesis also improves the stem theorem, without changing its parity or exceptional-label construction.

\begin{corollary}[A linear-logarithmic stem cutoff]\label{cor:sharper-stem-cutoff}
With $D_0=m+r+s+7$, the long-stem classification of Theorem~\ref{thm:long-stem-all} holds whenever some even $k\ge12$ satisfies
\[
 Q_k>k(N-1),\qquad k(D_0+2k)\le\left\lfloor\frac{\ell-7}{2}\right\rfloor-2k.
\]
In particular it holds if
\[
 \ell-1\ge10^4 D_0\log(2D_0).
\]
For $D_0\le300$ the elementary bound $\ell-1\ge40(D_0+42)+6$ also suffices.
\end{corollary}
\begin{proof}
In the proof of Theorem~\ref{thm:long-stem-all}, replace Lemma~\ref{lem:stem-power-jumps} by Lemma~\ref{lem:short-power-jumps}. The same layouts, core labelings and directed paths work; only the sufficient upper jump size changes from $k^2B$ to $kB$ for $B=D_0+2k$. This gives the new criterion. For the explicit bound write $t=\ell-1$, $L=\log(2D_0)>3$, $t_0=10^4D_0L$, and choose $k$ as in Lemma~\ref{lem:strong-primorial-k}. For $t\ge t_0$ we have $k\le K(t)=\max\{100,2\log(4t)+2\}$. At $t_0$, $\log(4t_0)<11+2L<6L$, hence $K(t_0)\le34L$, and $D_0+2K(t_0)<20D_0$ as in Corollary~\ref{cor:long-stem-cutoff}. Thus $K(t_0)(D_0+2K(t_0))\le680D_0L<t_0/3$. Monotonicity of $K(t)^j/t$ for $j=1,2$ gives $k(D_0+2k)<t/3$ for all larger $t$, while $\lfloor(t-6)/2\rfloor-2k>t/3$ follows from $(2K(t_0)+7/2)/t_0<1/6$ and the same monotonicity. This proves the explicit cutoff. For the last assertion set $S_j=2j(D_0+2j+2)+6$. The second stem condition holds when $t\ge S_j$. Since $S_{j+2}<T_{j+2}(D_0)$ for $j\ge20$, inequality~\eqref{eq:arc-overlap} at $M=D_0$ implies $Q_j>j(N-1)$ for $t<S_{j+2}$, using $N=t+D_0-6$. As the $S_j$ increase without bound, choosing the largest even $j\ge20$ with $S_j\le t$ proves the stated bound.
\end{proof}

Together with the long-arm results and the previous stem classification, Theorem~\ref{thm:long-cycle-arc} and Corollary~\ref{cor:long-cycle-common-root} settle the regimes in which the longer cycle arc is sufficiently long compared with the remaining path lengths (or the cycle is sufficiently long at a common root). The reduction at this stage is finite for each fixed shorter arc and pair of arm lengths; simultaneous long arcs, including comparable arcs with short arms, are treated in the next section.

\section{Prime-separated ladders and two-boundary scaffolds}\label{nav:sec:cycle-scaffolds}
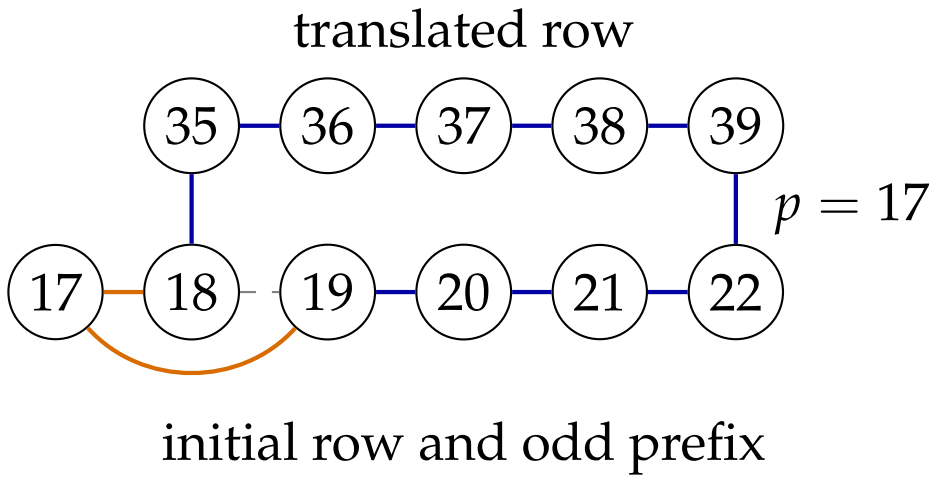
\begin{figure}[htbp]
\centering
\begin{tikzpicture}[font=\small,n/.style={circle,draw,fill=white,inner sep=2pt,minimum size=6mm}]
\foreach \i/\lab in {0/17,1/18,2/19,3/20,4/21,5/22}{\node[n] (a\i) at ({.9*\i},0) {\lab};}
\foreach \i/\lab in {1/35,2/36,3/37,4/38,5/39}{\node[n] (b\i) at ({.9*\i},1.1) {\lab};}
\draw[thick,blue!65!black] (a1)--(b1)--(b2)--(b3)--(b4)--(b5)--(a5)--(a4)--(a3)--(a2);
\draw[dashed,gray] (a1)--(a2);
\draw[thick,orange!85!black] (a1)--(a0) to[bend right=48] (a2);
\node[above] at (2.7,1.48) {translated row};
\node[below] at (2.7,-.72) {initial row and odd prefix};
\node[right] at (4.6,.55) {$p=17$};
\end{tikzpicture}
\caption[Prime-separated ladder splicing]{For $a=p=17$, $A=6$, $d=1$, the blue ladder perimeter is enlarged by replacing its dashed edge with the orange path through $17$. The two vertical edges have prime difference $17$, and the added odd--odd edge has difference two.}
\label{fig:prime-ladder-splice}
\end{figure}

The strict tripod theorem permits an odd cycle at the terminal of its even leg, but it does not by itself ensure a cycle on the labels of a prescribed terminal segment. The following construction preserves precisely that segment's label set when a prime reversal splits it into two intervals (Figure~\ref{fig:prime-ladder-splice}).

\begin{lemma}[Two boundary edges on an odd interval]\label{lem:odd-special-cycle}
Every odd-start interval of odd length $n\ge3$ has a coprime Hamiltonian cycle containing both its first and last consecutive pairs.
\end{lemma}
\begin{proof}
For $n=3$ use the triangle. For $n\ge5$ at least one of the two end blocks of length $n-1$ is Hamiltonian. For $n=5$ their starts differ by one modulo three, and for $n\ge7$ their four endpoints are distinct and $Q_{n-1}>n-1$ by~\eqref{eq:tadpole-primorial}. Take a special Hamiltonian cycle of the good block. Insert the omitted odd extreme into the consecutive edge at its adjacent end, replacing it by differences one and two. The edge at the other end is retained, proving the claim.
\end{proof}

\begin{lemma}[Prime-separated ladder splicing]\label{lem:prime-ladder-splice}
Let $a$ be odd, $p$ an odd prime dividing $a$, and $1\le d<A-1<p-1$, where $d$ is odd. The coprimality graph on
\[
 [a,a+A-1]\ \cup\ [a+p+d,a+p+A-1]
\]
has a Hamiltonian cycle, and the union has odd order $2A-d$.
\end{lemma}
\begin{proof}
The two equal rows $[a+d,a+A-1]$ and $[a+p+d,a+p+A-1]$ have at least two vertices each. Each row has consecutive edges; corresponding labels have difference $p$ and are coprime, since their offsets from $a$ are nonzero and less than $p$. Use the perimeter of this ladder as an even cycle. Replace its edge $\{a+d,a+d+1\}$ by the Hamiltonian path obtained from the special odd cycle on $[a,a+d+1]$ on deleting this edge. That interval starts odd and has odd length $d+2$. Its internal vertices are precisely the $d$ unused labels, which completes the odd Hamiltonian cycle.
\end{proof}

\begin{lemma}[Cycle insertion from a mixed-arm reversal]\label{lem:cycle-reversal-insert}
Suppose $m\ge3$ is odd, $\ell\ge2$ is even, and $r,s$ are positive odd integers. Write $D=m+\ell$, $L=D-1$, and $A=L/2$. For an even preceding boundary $b$, put $a=b+1$. Label the shorter or designated $r$-arm consecutively up to $b$, leaving the interval $[a,a+L+s]$. The desired remaining graph consists of an odd cycle, the stem, the branch, and the $s$-arm.
\begin{enumerate}
\item If an odd prime $q>L+1$ is coprime to $a$ and $[a+L+1,a+L+s]$ has a coprime Hamiltonian path starting at $a+q$, then the fork can be labeled.
\item Suppose $m\ne\ell+1$, $q>L+1$ is prime, $q\mid a$, and $q\le s+A+1$. Then the fork can be labeled.
\item Suppose $m=\ell+1$, $L+1<q<p$ are primes dividing $a$, $p-q\le A-2$, and $p+q\le2(s+A+1)$. Then the fork can be labeled.
\end{enumerate}
\end{lemma}
\begin{proof}
For item 1 give the branch label $a$, use $a+1,\ldots,a+L$ consecutively on the combined stem and opened cycle, and put the cycle on its last $m$ labels $[a+\ell,a+L]$. This is an odd-start odd interval and its first label is the stem attachment. The branch joins $b=a-1$ and the $s$-arm at $a+q$.

For item 2 consider the path of order $L+s+1$ from the tip of the opened cycle through the branch to the other leaf, with its branch at position $L+1$. Reverse the block of positions $u=A+1,\ldots,u+q-1$ in its consecutive order. This fits and Lemma~\ref{lem:prime-reversal} with $j=L+1$ gives branch label $b+q$. Indeed $q\mid b+1$, so $\gcd(b,q)=1$ and the boundary residues are $u-2,u-1$, strictly between zero and $q$. Here $A\ge2$.

If $m\le A$, the first $m$ path labels still form an odd-start interval and can be made a cycle, with its last path label assigned to the stem root. Otherwise the first $m$ positions carry exactly
\[
 [a,a+A-1]\ \cup\ [a+q+2A-m,a+q+A-1].
\]
For $m\ne\ell+1$ in this case, $m\ge A+2$, and $d=2A-m=\ell-1$ is positive odd, at most $A-2$. Lemma~\ref{lem:prime-ladder-splice} makes those labels into a cycle, retaining the label at position $m$ as its stem root. No label outside the first $m$ positions is changed.

For item 3 put $A'=A-(p-q)/2$, and reverse the positions $A'+1,\ldots,A'+p$ instead. The new branch offset relative to $b$ is $2A'+p-L=q$, and the upper position satisfies $A'+p=A+(p+q)/2\le L+s+1$. The reversal contains position $L+1$ since the new upper position exceeds $L+1$ and the lower position is at most $L+1$. The prime $p$ divides $a$ and the two boundary residues $A'-1,A'$ modulo $p$ are nonzero ($A'\ge2$); the branch joins $b$ by the coprime difference $q$. Now $m=A+1$, so $m-A'\ge2$, and $d'=2A'-m=A-1-(p-q)\ge1$ is odd. The same two-interval formula with $A',p$ replaces the first $m$ path labels by the ladder cycle. Every required edge outside the cycle remains as in the reversed path, finishing all three constructions.
\end{proof}

\begin{theorem}[Odd forks when an arm reaches the cycle--stem size]\label{thm:arm-cycle-stem}
Let $m$ be odd, $\ell\ge2$ even, and $1\le r\le s$ odd. Set $D=m+\ell$ and $L=D-1$. Then $F_{m,\ell;r,s}$ is uniformly prime whenever $s\ge D$. In addition, for $L\ge3300$ it suffices that
\[
 s\ge L/2+2k+\lceil L/50\rceil,
 \qquad k=\max\{100,2\lceil\log(722D)\rceil\}.
\]
In particular $s\ge3L/5$ suffices for $L\ge3300$. For an absolute constant $C$, the asymptotic sufficient condition is $s\ge L/2+CL^{0.525}$ for large $L$.
\end{theorem}
\begin{proof}
Odd starts already work by Corollary~\ref{cor:odd-even-stem-mixed}; consider an even start and use the $r$-arm as preceding path. Prime-power $D$ is covered by Theorem~\ref{thm:prime-power-fork}. In particular all $L<14$ are covered. If $m\ne\ell+1$ and $s\ge L+1$, use the choice of prime $q$ and the direct or complementary constructions in Lemma~\ref{lem:even-shorter-mixed} with even length $L$ and odd length $s$. Its proof supplies $L+1<q\le s+L/2+1$; when $q\nmid a$ it gives the required path, and when $q\mid a$ use item 2 of Lemma~\ref{lem:cycle-reversal-insert}. In the small modular cases the same choice of directed path is used.

More generally, two primes $q<p$ in the central interval
\begin{equation}\label{eq:ladder-prime-window}
 L+2k-3\le q<p\le\min\{L+s-2k+4,s+L/2+1\},
 \qquad p-q\le L/2-2
\end{equation}
suffice for any $m,\ell$, provided $Q_k>s-1$ and $k\ge8$ is even. Lemma~\ref{lem:central-odd-even} gives the path for either prime not dividing $a$. If both divide $a$, use item 2 for $m\ne\ell+1$ or item 3 for $m=\ell+1$.

By Theorems~\ref{thm:finite-reduction-two-leaf} and~\ref{thm:long-fork-odd-full}, we may assume $r<B(D)=\max(3302,16(D+2)+2)$ and $s<S_1(D)=20(D+B(D)+1)$. For $L\ge3300$, $S_1(D)<361D$ and the displayed choice of $k$ gives $Q_k>s-1$ and $2k\le L/16$, using Lemma~\ref{lem:strong-primorial-k}. Start at $z=L+2k-4\ge3300$. Two successive applications of Lemma~\ref{lem:explicit-small-relative-prime} give $z<q<p\le (126/125)^2z$, with
\[
 (126/125)^2z-z\le ((126/125)^2-1)(17L/16)<L/50.
\]
The stated sufficient bound on $s$ implies both upper inequalities and the gap inequality in~\eqref{eq:ladder-prime-window}. Also $2k+\lceil L/50\rceil\le L/10$ for $L\ge3300$, giving the simpler $3L/5$ bound. The asymptotic result follows by using two disjoint intervals of length $O(L^{0.525})$ after $z$ with Baker--Harman--Pintz instead of the explicit relative gap; enlarge $C$ to cover the logarithmic margins.

It remains to prove $s\ge D$ when $m=\ell+1$ and $L<3300$. Here $L$ is a multiple of four. Exclude prime-power $D$. For each remaining $L$, take the least even $k\ge8$ with $Q_k>S_1(D)$. The finite checks in Appendix Section~\ref{app:two-leaf-certificates} give the pair in~\eqref{eq:ladder-prime-window} at $s=L+1$ except for six lengths. For these lengths
\[
 (L,s_0)=(20,71),(32,71),(44,71),(56,73),(64,69),(84,89)
\]
the check succeeds at $s=s_0$ with the same $k$, hence for all larger $s<S_1(D)$ by monotonicity of the upper endpoints. For $L+1\le s<s_0$ use the least even $k\ge8$ with $Q_k>s-1$. The same test succeeds except for
\[
 (L,s)=(20,21),(20,23),(20,25),(20,27),(20,29),(20,31),(32,33),(32,35).
\]
For these eight pairs test all $15015$ choices of $a=2j+1\pmod {30030}$. Seek two odd primes $L+1<q<p<L+s$ satisfying $p-q\le L/2-2$ and $p+q\le2(s+L/2+1)$. For each prime seek a directed construction as in Lemma~\ref{lem:even-shorter-mixed}, using connector prime in $\{3,5,7,11,13\}$ and an even subblock of length at most sixteen (including length two). Every residue has such a pair. The directed path tests depend only on the stipulated period; whether $a$ is divisible by $q$ or $p$ is tested only at the final choice between items 1 and 3. Thus the finite arithmetic covers every translated interval, proving the theorem.
\end{proof}

\begin{figure}[htbp]
\centering
\begin{tikzpicture}[font=\small,n/.style={circle,draw,fill=white,inner sep=2pt,minimum size=6mm}]
\foreach \i/\lab in {0/29,1/30,2/31,3/32,4/33,5/34,6/35}{\node[n] (a\i) at ({.73*\i},0) {\lab};}
\foreach \i/\lab in {1/59,2/60,3/61,4/62,5/63,6/64}{\node[n] (b\i) at ({.73*\i},1.05) {\lab};}
\draw[thick,blue!65!black] (a1)--(b1)--(b2)--(b3)--(b4)--(b5)--(b6)--(a6)--(a5)--(a4)--(a3)--(a2);
\draw[thick,orange!85!black] (a1)--(a0) to[bend right=48] (a2);
\node[n] (t) at (-.1,1.93) {58};\node[n,fill=blue!12] (x) at (-.1,2.85) {57};
\draw (b1)--(t)--(x);
\node[n] (r1) at (-1.25,2.85) {28};\node[n] (r2) at (-2.0,2.85) {27};\node[n] (r3) at (-2.75,2.85) {26};
\draw[thick] (x)--(r1)--(r2)--(r3);
\node[n] (s1) at (.95,2.85) {56};\node[n] (s2) at (1.75,2.85) {55};\node at (2.55,2.85) {$\cdots$};\node[n] (s3) at (3.38,2.85) {36};\node[n] (s4) at (4.3,2.85) {65};\node at (5.05,2.85) {$\cdots$};\node[n] (s5) at (5.85,2.85) {88};
\draw (x)--(s1)--(s2)--(2.15,2.85);\draw (2.95,2.85)--(s3);\draw[thick,blue!65!black] (s3)--(s4);\draw (s4)--(4.66,2.85);\draw (5.43,2.85)--(s5);
\node at (1.8,3.4) {$s=45$};
\end{tikzpicture}
\caption[A reversed-leg labeling of an odd-cycle fork]{A labeling of $F_{13,2;3,45}$ on $[26,88]$, with $L=14$, $a=q=29$ and $D=15$ not a prime power. Reversing positions $8$ through $36$ in the combined path makes the two cycle rows, joined by the ladder splice. The long arm descends from $56$ to $36$, jumps to $65$ and ascends through $88$.}
\label{fig:cycle-ladder-fork}
\end{figure}
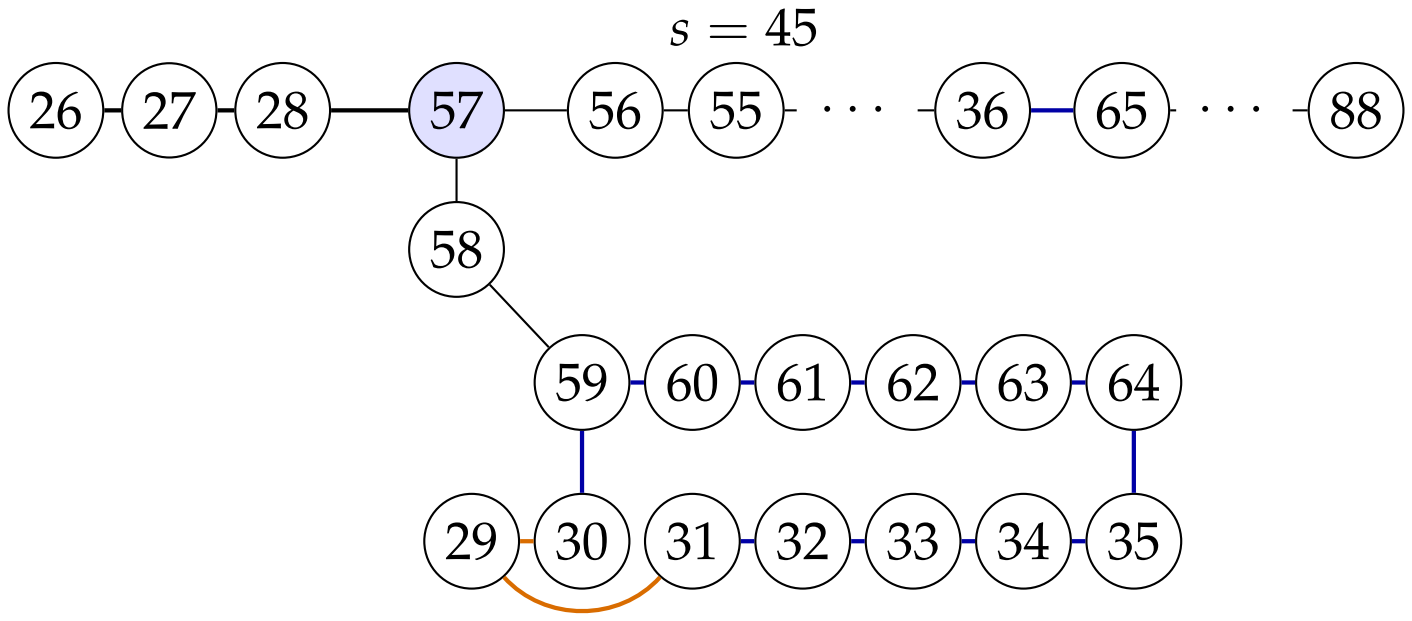

\subsection{Two-boundary scaffolds with prime-power separation}
The shared cycle-closure covers of Theorem~\ref{thm:shared-fork-99} have bounded cycle--stem size. We now give a different finite certificate whose validity does not bound that size. The labels near both ends of the full interval are used as a scaffold, and the entire intervening odd interval is filled by the Hamiltonicity theorem. The variable long edges have a common prime-power difference.

\begin{lemma}[Symbolic boundary scaffolds]\label{lem:boundary-scaffold}
Fix $h\ge1$ and two core arm lengths $u,v$. Let $D>99$ be odd, $q=D-2h=p^e$ with $p$ an odd prime, $e\ge1$, and write
\[
 N=D+u+v,\qquad c=u+v+2h-1,\qquad C=a+N-1=a+q+c.
\]
Suppose $p>\max(5,c)$. Use the labels in the two boundary blocks
\[
 B_L=[a,a+L-1],\qquad B_R=[C-R+1,C].
\]
Assume their complement $J=[a+L,C-R]$ is an odd-start interval of odd length at least three. A local edge, possibly from a boundary label to one of the first two or last two labels of $J$, is admissible if either of these conditions holds:
\begin{enumerate}
\item the two labels lie at offsets from the same end of $[a,C]$, their difference is supported on $\{2,3,5\}$, and their coprimality test holds modulo $30$;
\item they have offsets $i,j$ from opposite ends, with $i+j=c$, and $p\nmid a+i$ for the offset $i$ measured from the left.
\end{enumerate}
Admissibility of every such edge is decided by $(q\bmod30,a\bmod30,k)$, where $k\in\{-1,0,\ldots,c\}$ records the unique offset $i\in[0,c]$ with $p\mid a+i$, or $-1$ when none exists.

There are two ways to complete a scaffold made of admissible edges. Write $P$ for the path between the two arm leaves, with its branch at distance $u$ from the first leaf.
\begin{enumerate}
\item If the boundary blocks consist of $P$ and a stem beginning at the branch, of $t$ edges, ending at the boundary consecutive to $J$, then for any even $\ell\ge t+1$ with $t$ odd the remaining vertices of $F_{m,\ell;u,v}$ can be labeled on $J$, provided $D=m+\ell$ and $m$ is odd.
\item If the boundary blocks consist of $P$, the entire stem of length $\ell$, and a path of $w\ge2$ local cycle vertices containing the stem attachment, with $w$ even, and the ends of that path have admissible edges to a consecutive boundary pair in $J$, then the remainder of the cycle can be filled by $J$, provided $m=|J|+w$ is odd.
\end{enumerate}
Prescribed leaf labels on the scaffold are unchanged by either completion.
\end{lemma}
\begin{proof}
An edge at the same end depends only on the small prime factors of its difference and on $a$ and $C$ modulo $30$. For opposite ends its difference is $C-a-i-j=q$. The gcd is one exactly when $p\nmid a+i$. Since $p>c$, the forbidden index is unique if it exists; $p>5$ also implies $q$ is a unit modulo $30$.

For the first completion, enter $J$ at the endpoint consecutive to the terminal of the local stem. Its size is $D-(t+1)=m+\ell-t-1$. Use $\ell-t-1$ labels consecutively in this direction, followed by the odd cycle block of length $m$. This count of initial labels is even, so the cycle block begins odd in the forward or reflected orientation. Theorem~\ref{thm:interval-hamiltonicity} gives a Hamiltonian cycle, rooted at the adjacent extreme. The edge into $J$ and the consecutive stem edges are coprime. For the second completion, Lemma~\ref{lem:odd-special-cycle} supplies an odd-interval Hamiltonian cycle containing the specified consecutive boundary pair. Delete that pair's edge and join the endpoints of the resulting Hamiltonian path to the two local cycle ends. This results in a single cycle, with all other edges and the attachment unchanged. The labels are used bijectively in both constructions.
\end{proof}

\begin{theorem}[Unbounded odd-cycle forks from prime-power boundary differences]\label{thm:prime-boundary-scaffolds}
Let $m\ge3$ be odd, $\ell\ge0$ even, and $r,s\ge1$. Put $D=m+\ell$. Suppose for at least one $h\in\{1,\ldots,7\}$,
\[
 D-2h=p^e,\qquad p\text{ prime},\quad p>2h+5,\quad e\ge1.
\]
Then
\[
 F_{m,\ell;r,s}\text{ is uniformly prime}
 \quad\Longleftrightarrow\quad
 \alpha(F_{m,\ell;r,s})\ge\left\lceil\frac{D+r+s}{2}\right\rceil.
\]
There is no bound on $D$ or on either arm length.
\end{theorem}
\begin{proof}
The case $D\le99$ follows from Theorem~\ref{thm:shared-fork-99}. For $D>99$, use the following symbolic scaffold profiles (Appendix Section~\ref{app:two-leaf-certificates}):
\begin{center}\small
\begin{tabular}{ccl}
\toprule
Core $(u,v)$ & Start & Prescribed terminal labels\\
\midrule
$(1,1)$ & even & none (signed reflection allowed)\\
$(2,2)$ & odd & lower and upper\\
$(1,3)$ & even & upper (on the arm of length three)\\
$(3,3)$ & even & lower and upper\\
$(1,2)$ & even & none; $\ell=0$\\
$(3,2)$ & even & lower and upper; $\ell=0$\\
$(1,4)$ & even & upper (on the arm of length four); $\ell=0$\\
\bottomrule
\end{tabular}
\end{center}
For $h\in\{1,2,4\}$ use $(2,2)$; for the other $h$ use $(3,3)$ instead. In each of the first four applicable core types the threshold $E$ in the following table means that the stem-completion scaffold is available for $\ell\ge E$, and either a shorter stem scaffold or a cycle-completion scaffold for every even $0\le\ell<E$.
\begin{center}\small
\begin{tabular}{crrrr}
\toprule
$h$ & $(1,1)$ & $(2,2)$ & $(1,3)$ & $(3,3)$\\
\midrule
1 & 6 & 6 & 6 & -- \\
2 & 10 & 8 & 8 & -- \\
3 & 10 & -- & 10 & 8 \\
4 & 18 & 12 & 12 & -- \\
5 & 14 & -- & 14 & 12 \\
6 & 16 & -- & 16 & 16 \\
7 & 18 & -- & 18 & 16 \\

\bottomrule
\end{tabular}
\end{center}
For the final three core types only the cycle-completion case $\ell=0$ is needed. The certificate checks every symbolic case, not a sample of $q$ or $a$. There are $169$ profiles and $277\,920$ symbolic cases; the largest scaffold uses $22$ boundary labels. For a core $(u,v)$ we have $c=u+v+2h-1\le2h+5<p$. All actual local differences within one end have prime factors in $\{2,3,5\}$, and opposite-end differences are $q$. The verifier checks the respective edge conditions and exact path coverage, the prescribed terminals, parity, and the required boundary ports. Since $D>99$, the middle interval has length at least three for every stored scaffold. Thus Lemma~\ref{lem:boundary-scaffold} completes the labels on every interval, of arbitrary magnitude and order.

By Proposition~\ref{prop:two-leaf-alpha}, two even arms are inadmissible here. Suppose both arms are odd. Odd-start intervals are covered by Lemma~\ref{lem:odd-start-common}. For an even start and $r=s=1$ use the first profile directly; its possible signed reflection preserves the even starting parity, since the order is odd. If the shorter arm has length one and $s\ge3$, use $(1,3)$ on the interval after removing $s-3$ labels from the upper end, and append them consecutively. If both arms are at least three, for $h\in\{1,2,4\}$ remove $r-2$ and $s-2$ labels from the respective ends. These counts are odd, so the remaining interval starts odd and has the $(2,2)$ labeling. For the other $h$, remove $r-3$ and $s-3$ instead, both even, and use the even-start $(3,3)$ labeling. Lemma~\ref{lem:two-leaf-terminal} restores both paths.

For mixed arm parities and positive stem use Corollary~\ref{cor:odd-even-stem-mixed}. If $\ell=0$, take the odd arm first and the even arm second, orienting the full interval to start even (its order is even). When $r=1,s=2$ the $(1,2)$ profile suffices. When $r=1,s\ge4$, remove $s-4$ upper labels, use $(1,4)$ with the upper terminal, and append the removed labels. When $r\ge3,s\ge2$, remove $r-3$ and $s-2$ labels from the respective ends, both even, and use $(3,2)$. This covers every admissible arm pair. Necessity is the independence obstruction.
\end{proof}

\begin{figure}[htbp]
\centering
\begin{tikzpicture}[font=\small, n/.style={circle,draw,fill=white,minimum size=6.3mm,inner sep=1pt}, j/.style={draw,rounded corners,fill=green!10,align=center,minimum height=9mm}]
\begin{scope}
\node[n] (a) at (0,0) {1};
\node[n] (b) at (1.05,0) {104};
\node[n,fill=orange!14] (x) at (2.2,0) {107};
\node[n] (d) at (3.3,0) {108};
\node[n] (e) at (4.4,0) {109};
\draw[blue!70!black,thick] (a)--node[above] {$103$} (b);
\draw (b)--(x)--(d)--(e);
\node[n] (f) at (2.2,-.85) {106};
\node[n] (g) at (2.2,-1.7) {105};
\node[n] (z) at (3.4,-1.7) {2};
\draw (x)--(f)--(g);
\draw[blue!70!black,thick] (g)--node[above] {$103$} (z);
\node[j] (J) at (5.90,-1.7) {$J=[3,103]$\\stem, then cycle};
\draw (z)--(J);
\node[anchor=west] at (-.2,.65) {(a) Stem completion, $m=45$, $\ell=60$};
\end{scope}
\begin{scope}[yshift=-3.25cm]
\node[n] (a) at (0,0) {1};
\node[n] (b) at (1.05,0) {2};
\node[n,fill=orange!14] (x) at (2.2,0) {105};
\node[n] (d) at (3.3,0) {104};
\node[n] (e) at (4.4,0) {109};
\draw (a)--(b);
\draw[blue!70!black,thick] (b)--node[above] {$103$} (x);
\draw (x)--(d)--(e);
\node[n] (f) at (2.2,-.85) {106};
\node[n] (g) at (2.2,-1.7) {107};
\node[n] (z) at (3.3,-1.7) {108};
\draw (x)--(f)--(g)--(z);
\node[j] (J) at (5.90,-1.7) {$J=[3,103]$\\path $103\ \cdots\ 102$};
\draw (z)--(J);
\draw (J.south) to[bend left=30] (g.south);
\node[anchor=west] at (-.2,.65) {(b) Cycle completion, $m=103$, $\ell=2$};
\end{scope}
\end{tikzpicture}
\caption[Two prime-power boundary scaffold completions]{Both examples have $D=105$, $q=103$ and core arms $(2,2)$, on $[1,109]$. The blue edges have difference $103$. In (a) the stem enters the middle at $3$, with the cycle on $[59,103]$. In (b) the middle interval supplies a Hamiltonian path between $103$ and $102$, while the consecutive local edge $107$--$108$ completes the odd cycle. The two connections to the middle have difference five. Both leaves retain their prescribed extreme labels.}
\label{fig:boundary-scaffold-completions}
\end{figure}
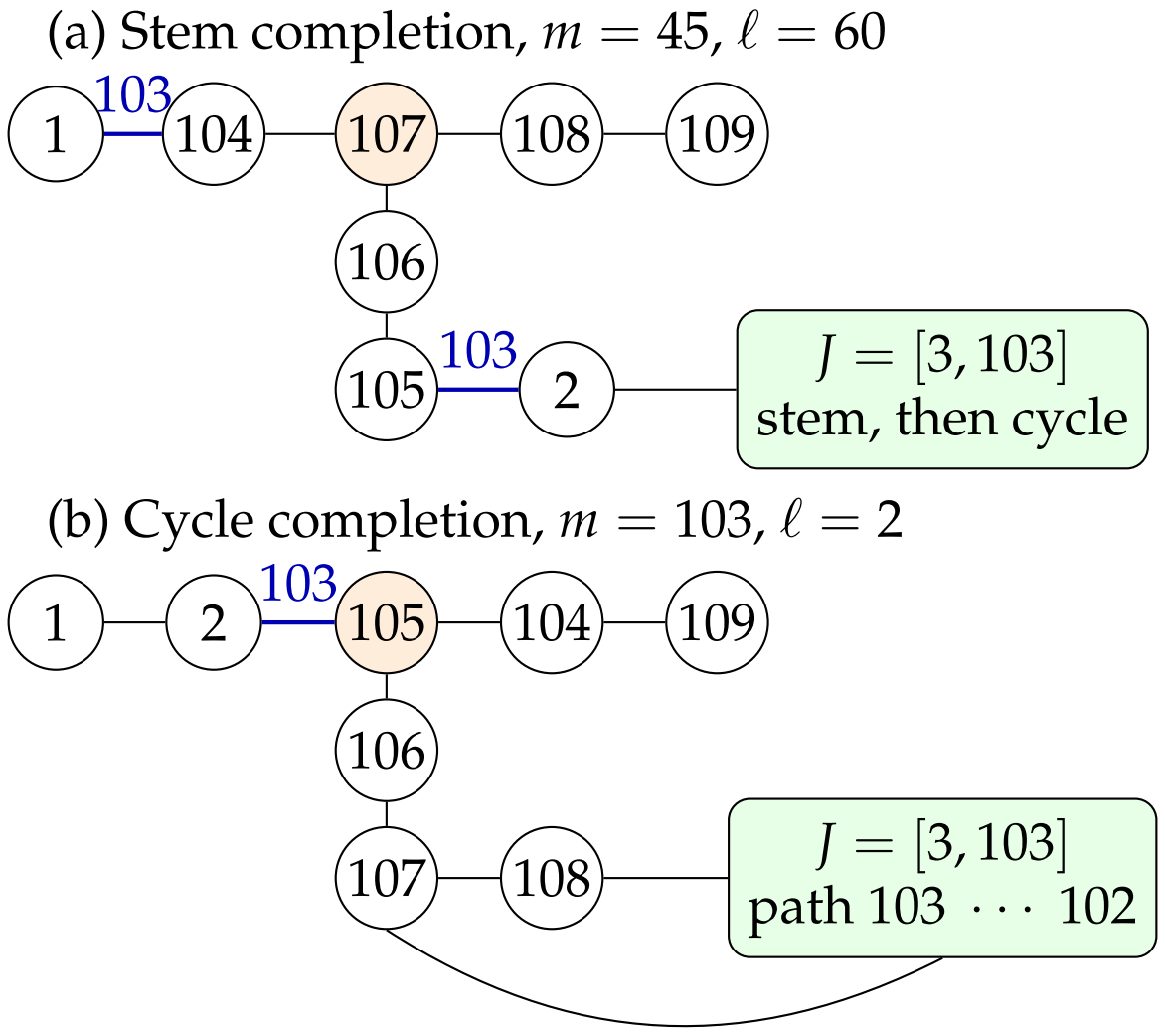

The theorem covers infinitely many composite, non-prime-power values of $D$. For example, primes $p\equiv13\pmod{15}$ give $D=p+2$ divisible by both three and five, and the infinitude of these primes follows from Dirichlet's theorem. The construction uses the symbolic long difference itself, not any assumption about the prime divisors of $D$. It does not assert that every odd composite $D$ has a prime power in the stated neighborhood.

\subsection{Two-factor boundary differences}
In the preceding construction, a large prime factor of the jump deletes at most one rung. The same symbolic method admits some jumps with two distinct prime factors, provided each factor is larger than the full range of rung indices.

\begin{theorem}[Two-factor boundary scaffolds]\label{thm:two-factor-boundary}
Let $m\ge3$ be odd, $\ell\ge0$ even, and $D=m+\ell$. Suppose $q=D-2h$ has at most two distinct prime factors, each greater than $2h+5$, with $h$ and $q\bmod30$ as follows:
\begin{center}\small
\begin{tabular}{cl}
\toprule
$h$ & Allowed residues of $q$ modulo $30$\\
\midrule
2 & $7,11,17,19,23,29$\\
3 & $1,11,13,17,19,29$\\
4 & $1,7,11,13,17,19,23,29$\\
\bottomrule
\end{tabular}
\end{center}
For arbitrary $r,s\ge1$, the graph $F_{m,\ell;r,s}$ is uniformly prime if and only if its independence number is at least $\lceil(D+r+s)/2\rceil$. There is no bound on $D$.
\end{theorem}
\begin{proof}
For $D\le99$ apply Theorem~\ref{thm:shared-fork-99}. Otherwise retain the two boundary blocks, with $C-a=q+c$ and $c=u+v+2h-1$ for core arms $(u,v)$. The same-end differences have exactly the previous test modulo $30$. A rung of difference $q$ at index $i$ is now allowed precisely when $\gcd(a+i,q)=1$. Each of the at most two prime factors of $q$ forbids at most one index in $[0,c]$, since $c\le2h+5$. Thus there are at most two forbidden indices. We may enlarge their set to exactly two and ignore any additional edges so removed.

The completion argument of Lemma~\ref{lem:boundary-scaffold} applies verbatim to any admissible scaffold, because its geometric part uses only coprimality of the displayed edges and the parity and length of the remaining interval. In the core $(1,1)$ case, signed reflection sends a forbidden set $K$ to $c-K=\{c-i:i\in K\}$ and sends the residue of $a$ to $-a-q-c$ modulo $30$.

The exact two-forbidden-index covers in Appendix Section~\ref{app:two-leaf-certificates} verify all residues in the table and every two-element subset of $[0,c]\cap\mathbb Z$. For the $(1,1),(1,3),(3,3)$ cores they verify the even-start stem completion with threshold $2h+4$, and all shorter even stem lengths by stem or cycle completion. The prescribed terminals are respectively unrestricted, upper only, and both. The mixed common-root cores $(1,2),(1,4),(3,2)$ are verified on even starts with the same terminal requirements as in Theorem~\ref{thm:prime-boundary-scaffolds}. The certificate consists of $63$ profiles, $261\,932$ scaffolds, and $331\,170$ symbolic cases; every local scaffold has at most eighteen labels.

For even starts with two odd arms, use $(1,1)$ directly, extend the upper terminal of $(1,3)$ by an even number of labels when one arm is one, or extend both terminals of $(3,3)$ by even numbers when both arms are at least three. Odd starts follow from Lemma~\ref{lem:odd-start-common}. Mixed positive-stem arms follow from Corollary~\ref{cor:odd-even-stem-mixed}; the mixed common-root cases follow by orienting to even start and extending the mixed cores exactly as in Theorem~\ref{thm:prime-boundary-scaffolds}. The independence obstruction excludes the inadmissible cases.
\end{proof}

\begin{corollary}[A combined odd-cycle range]\label{cor:odd-boundary-1148}
All odd-cycle fork and common-root forms with $D\le1148$ satisfy the independence characterization, with no bound on the arms.
\end{corollary}
\begin{proof}
For odd stems use Theorem~\ref{thm:odd-stem-complete}. For even stems and odd $D\le99$ use Theorem~\ref{thm:shared-fork-99}. An odd integer $101\le D\le1147$ is either a prime power, in the prime-power neighborhood of Theorem~\ref{thm:prime-boundary-scaffolds}, or in the two-factor neighborhood of Theorem~\ref{thm:two-factor-boundary}. This is an exact integer factorization check in Appendix Section~\ref{app:two-leaf-certificates}. The first odd integer outside those three arithmetic conditions is $1149$. The prime-power case follows from Theorem~\ref{thm:prime-power-fork}.
\end{proof}

\subsection{Uniform ladder repairs without a bound on the jump offset}
Prime labeling of ladder graphs is a classical problem; for ordinary prime and cyclic ladder labelings, see Berliner, Dean, Hook, Marr, Mbirika and McBee~\cite{BerlinerEtAl2016}. Our use of a ladder is different: its two rows are separated by a variable prime power and a missing rung is repaired inside a small fixed-width window. The remainder of the interval is then used for an arbitrary cycle or stem.

\begin{lemma}[Local repairs of an alternating ladder]\label{lem:uniform-ladder-repair}
Take two rows with labels $A+i,A+q+i$ at columns $i=0,\ldots,w-1$, where $q$ is odd and coprime to $30$. Use all corresponding rungs except one at column $j$; require the retained rungs to be coprime. Within each row allow coprime edges of odd difference supported on $\{3,5\}$.
\begin{enumerate}
\item For $w=7$ and $2\le j\le4$ there is a spanning alternating path from the first vertex in either row to the last vertex in the other row.
\item For $w=5$ and $j=1$, include the extra vertex at column $-1$ in the starting row. There is a spanning alternating path from that extra vertex to the last vertex in the other row.
\item For $w=5$ and $j=3$, include the extra vertex at column $5$ in the other row. There is a spanning alternating path from the first vertex in the starting row to that extra vertex.
\end{enumerate}
\end{lemma}
\begin{proof}
All same-row edge tests are decided by $A,q$ modulo $30$. For each of the five width, missing-column and extra-vertex profiles, each of the thirty residues of $A$, each of the eight units $q$ modulo $30$, and either starting row, the exact paths in Appendix Section~\ref{app:two-leaf-certificates} satisfy the required endpoint, permutation, edge support and coprimality checks. This gives $2400$ cases. Rung tests use no residue information beyond the stipulated missing rung and coprimality of the retained rungs. Same-row differences are odd as are all rung differences, so the paths alternate.
\end{proof}

\begin{lemma}[Lower-terminal ladder with three good rungs]\label{lem:lower-terminal-ladder}
Let $m\ge3$ be odd, $\ell\ge0$ even, $r,s\ge1$, $D=m+\ell$, and $N=D+r+s$. Suppose $q=D-2h=p^e$, with $h\ge4$, $p$ prime and $p>c=r+s+2h-1$. On an interval $[a,C]$ of order $N$, suppose $a+r$ is odd and the rung indices
\[
 r,\qquad d=r+s+1,\qquad c
\]
are good, meaning $p\nmid a+i$ at each of them. There is a coprime labeling of $F_{m,\ell;r,s}$ with the leaf on the $r$-arm at the lower endpoint $a$ if either
\begin{enumerate}
\item $\ell\ge s+4h+1$, or
\item some even $k\ge12$ satisfies $Q_k>N-1$ and
\begin{equation}\label{eq:uniform-ladder-size}
 D\ge4r+5s+12h+8+10k.
\end{equation}
\end{enumerate}
\end{lemma}
\begin{proof}
The full interval satisfies $C=a+q+c$. Since $p>c$, at most one index $i_*\in[0,c]$ is forbidden. There is no restriction on its parity; only the three specified rungs must be good. Label the path between the two leaves consecutively by $a,\ldots,a+r+s$, with branch $x=a+r$. Start the remaining path at the branch, use the rung to $a+q+r$, and traverse the upper row through column $d-1$. From there we wish to traverse both rows at columns $d,\ldots,c$, starting in the upper row. There are
\[
 w=c-d+1=2h-1\ge7
\]
columns, an odd number. If all rungs are good, use the column-by-column path, crossing each rung and then stepping to the next column in the current row. It ends at the lower label $a+c$.

If the bad rung is in the ladder, its relative position $j=i_*-d$ satisfies $1\le j\le w-2$ because the endpoint rungs are good. For $2\le j\le w-3$ use the seven-column repair from Lemma~\ref{lem:uniform-ladder-repair}, starting at relative column $u=\max(0,j-4)$. Then $0\le u\le w-7$ and $2\le j-u\le4$. Use the ordinary path on the preceding and succeeding columns; the repaired path has the same entry and exit rows as seven ordinary columns. The two joins are consecutive in their respective rows. If $j=1$, use the five-column prefix repair, incorporating the upper label at column $d-1$ as the entry vertex and traversing the remaining columns ordinarily. If $j=w-2$, use ordinary columns up to $c-5$, followed by the five-column suffix repair on columns $c-4,\ldots,c$ with extra lower label $a+c+1$. The extra label is available since $q>c$ and $r\ge1$.

In all cases we have constructed a coprime alternating path from $x$ to
\[
 v=a+c+\sigma,\qquad
 t=s+4h-1+\sigma
\]
where $t$ is its number of edges and $\sigma=1$ only for the suffix repair, otherwise $\sigma=0$. Besides the two arms this path uses exactly the remaining low labels through $v$ and the upper labels $a+q+r,\ldots,C$. The unused interval is $[v+1,z]$, where $z=a+q+r-1$ is odd. These statements follow directly by listing the column sets and hold for all $w$, without storing separate paths for different $h$.

If $\ell\ge t$, continue consecutively to the cycle root at distance $\ell$ from the branch, then use the remaining odd interval of size $m$ for the cycle. If $\ell=t$, the last local vertex itself is the first label of that cycle block. Its label is odd because the branch is odd and the stem length is even. The same parity argument holds when $\ell>t$. The resulting cycle block ends at $z$ and is Hamiltonian by Theorem~\ref{thm:interval-hamiltonicity}. This proves item 1 because $t\le s+4h$ and $\ell\ge s+4h+1$.

For item 2 only the case $\ell<t$ remains. The inequality $Q_k>N-1$ permits at most one multiple of $Q_k$ in the full interval. If $Q_k\mid z$, modify the upper prefix to visit the two unused labels $z,z-1$: immediately after $a+q+r=z+1$, use successively $z,z-1,z+2$, then resume the ordinary upper prefix at $z+2$. The jump from $z-1$ to $z+2$ has difference three and is coprime since $3\mid z$. The upper prefix has room for $z+2$ because $s\ge1$. If a prefix repair is used, its entry vertex is simply kept as previously, even when it is $z+2$. This modification adds two vertices to the local path and changes the final unused endpoint to $z-2$, which is not divisible by $Q_k$. Denote the number of reserved vertices by $e\in\{0,2\}$, and put
\[
 J=[b,z'],\quad b=a+c+\sigma+1,\quad z'=a+q+r-1-e.
\]
Its order is $M=D-s-4h-\sigma-e$; the numerical hypothesis ensures that it is nonempty and much longer than the reserve. The local path is still alternating, and $z'$ is odd and not exceptional.

Let $u_0$ be the label of the vertex at distance $\ell$ along the local path from the branch (the branch itself for $\ell=0$). It is odd. It is outside $J$, on one side or the other, and its distance to the nearest endpoint of $J$ is at most
\[
 B=c+2.
\]
Indeed on the low side the largest possible distance is $c+\sigma+1$, and on the high side it is at most $c-r+1+e=s+2h+e$. Choose the least power of two $P\ge B+2k$ and its double. Both are less than $4(B+2k)$ except that the weaker non-strict upper bound also suffices. The two possible labels $y=u_0\pm P$ and $u_0\pm2P$, taking the sign towards $J$, are odd and central in $J$: their distances from either endpoint are at least $2k$, since
\[
 M-1\ge D-s-4h-4\ge 4(B+2k)+2k
\]
by~\eqref{eq:uniform-ladder-size}. The corresponding two labels $y-1$ are distinct, so at least one is not divisible by $Q_k$. Use that landing. By Lemma~\ref{lem:directed-central-path}, $J$ has a coprime Hamiltonian path from $y$ to $b$. In this odd-starting-vertex, odd-far-endpoint case its proof gives an alternating path. Reverse it and prepend the local terminal $v=b-1$. Finally close the cycle at $u_0$ using the dyadic edge to $y$; since $u_0$ is odd, this edge is coprime. The first $\ell$ edges of the local path form the stem, and the remaining local path together with $J$ and the closing edge forms a simple cycle of length $m$. All labels are used once. The prescribed lower leaf has not been changed.
\end{proof}

\begin{theorem}[Uniform prime-power ladders for odd-cycle forks]\label{thm:uniform-ladder-forks}
Let $m,r,s$ be odd, $1\le r\le s$, $\ell\ge0$ even, $D=m+\ell$, and $N=D+r+s$. Suppose
\[
 q=D-2h=p^e,\qquad h\ge4,\quad p>r+s+2h-1,
\]
where $p$ is prime. There is no upper bound on $h$. Then $F_{m,\ell;r,s}$ is uniformly prime if either
\begin{enumerate}
\item $\ell\ge s+4h+1$, or
\item some even $k\ge12$ satisfies $Q_k>N-1$ and
\eqref{eq:uniform-ladder-size}.
\end{enumerate}
The second condition holds independently of the stem length, including at a common cycle root.
\end{theorem}
\begin{proof}
Odd starts are covered by Lemma~\ref{lem:odd-start-common}. On even starts put $c=r+s+2h-1$ and $d=r+s+1$, and denote the unique forbidden index in $[0,c]$ by $i_*$ if it exists. Since $r,s$ are odd, the order is odd and the signed reflected interval also starts even. Its forbidden index is $c-i_*$ if the original one is $i_*$. Because $c$ is odd, one orientation has no forbidden odd index. The branch index $r$ and the ladder endpoints $d,c$ are all odd, hence good in that orientation. Lemma~\ref{lem:lower-terminal-ladder} applies, and reflection if needed restores the original interval.
\end{proof}

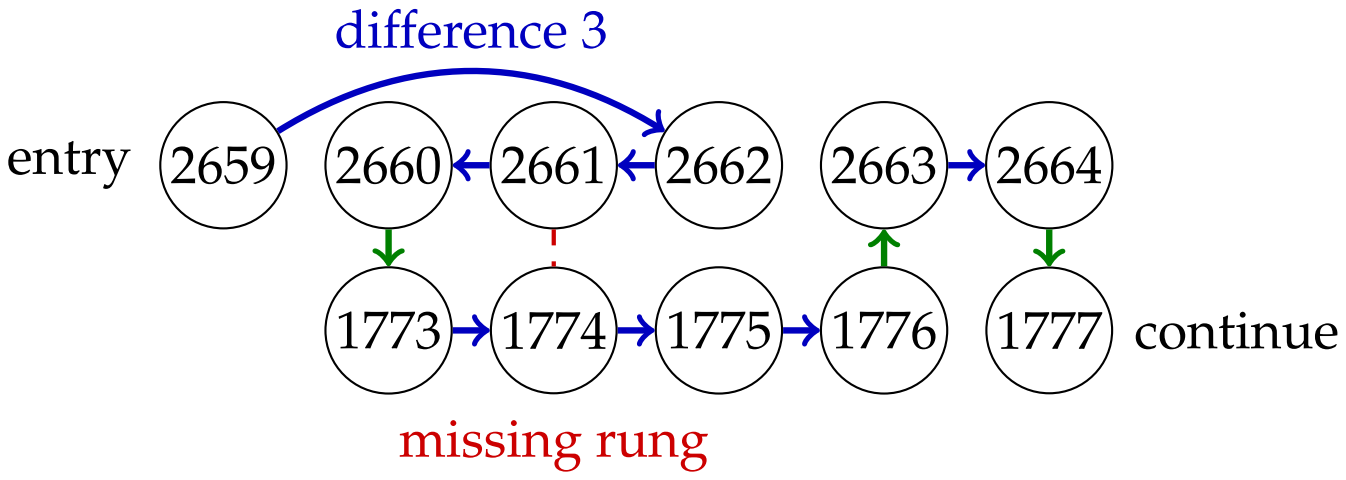
\begin{figure}[htbp]
\centering
\begin{tikzpicture}[font=\small,n/.style={circle,draw,fill=white,minimum size=7mm,inner sep=1pt},scale=.95]
\foreach \i/\lab in {-1/2659,0/2660,1/2661,2/2662,3/2663,4/2664}{\node[n] (u\i) at (1.15*\i,1.15) {\lab};}
\foreach \i/\lab in {0/1773,1/1774,2/1775,3/1776,4/1777}{\node[n] (l\i) at (1.15*\i,0) {\lab};}
\draw[red!80!black,dashed,thick] (u1)--(l1);
\draw[blue!75!black,very thick,->] (u-1) to[bend left=32] node[above] {difference $3$} (u2);
\draw[blue!75!black,very thick,->] (u2)--(u1);
\draw[blue!75!black,very thick,->] (u1)--(u0);
\draw[green!50!black,very thick,->] (u0)--(l0);
\draw[blue!75!black,very thick,->] (l0)--(l1);
\draw[blue!75!black,very thick,->] (l1)--(l2);
\draw[blue!75!black,very thick,->] (l2)--(l3);
\draw[green!50!black,very thick,->] (l3)--(u3);
\draw[blue!75!black,very thick,->] (u3)--(u4);
\draw[green!50!black,very thick,->] (u4)--(l4);
\node[anchor=east] at (-1.65,1.15) {entry};
\node[anchor=west] at (5.05,0) {continue};
\node[below,red!80!black] at (1.15,-.48) {missing rung};
\end{tikzpicture}
\caption[Fixed-width repair inside an arbitrarily long ladder]{For $D=903$, $q=887$, $h=8$, $r=s=1$, and even start $a=1770$, the rung $1774$--$2661$ is not coprime. The five-column prefix repair includes the extra upper label $2659$, follows the directed blue and green edges, and returns to the ordinary alternating ladder at $1777$. Each green edge has difference $887$. The dashed rung is omitted. The same finite repair works at any translated ladder position and does not restrict its total width.}
\label{fig:uniform-ladder-repair}
\end{figure}

\begin{corollary}[Unrestricted cycle--stem size for short arms]\label{cor:all-D-small-arms}
Let $m$ be odd, $\ell\ge0$, and $r,s$ odd positive integers with $r\le s$. Put $D=m+\ell$. For arbitrary $D$ the graph $F_{m,\ell;r,s}$ is uniformly prime if $r+s\le D/7$. For $D\ge4000$ the stronger condition $r+s\le D/6$ suffices. In particular, every odd-cycle fork or common-root graph with two odd arms satisfying $r+s\le164$ is uniformly prime, for all cycle and stem lengths.
\end{corollary}
\begin{proof}
Odd stems follow from Theorem~\ref{thm:odd-stem-complete}, so take even stems and odd $D$. For $D\le1148$ use Corollary~\ref{cor:odd-boundary-1148}. For each odd $903\le D<4000$ take the largest prime $q<D$ and $h=(D-q)/2$. If $h\le7$, use Theorem~\ref{thm:prime-boundary-scaffolds}. Otherwise choose the least even $k\ge12$ with $Q_k>D+\lfloor D/7\rfloor-1$. The finite arithmetic bridge in Appendix Section~\ref{app:two-leaf-certificates} verifies
\[
 D\ge5\lfloor D/7\rfloor+12h+8+10k
\]
for every such $D$. This implies~\eqref{eq:uniform-ladder-size}, and since $q=D-2h$ is prime it also implies $q>r+s+2h-1$.

For $D\ge4000$, take $x=125(D-1)/126\ge3300$. Lemma~\ref{lem:explicit-small-relative-prime} gives an odd prime $q<D$ with $D-q<D/126+1$, so $12h<D/21+6$. Again $h\le7$ is already covered. For $4000\le D\le10^{12}$ choose $k=40$, since $Q_{40}=3710369067405>7\cdot10^{12}/6$. If $r+s\le D/6$, then
\[
 4r+5s+12h+8+10k
 <\frac{37D}{42}+414\le D.
\]
For larger $D$, choose $k=2\lceil\sqrt D\rceil$. By~\eqref{eq:tadpole-primorial}, $Q_k>2k^2>N-1$; also $10k+14\le20\sqrt D+34<5D/42$. The same bound proves~\eqref{eq:uniform-ladder-size}. In both ranges this bound gives $q>r+s+2h-1$, so Theorem~\ref{thm:uniform-ladder-forks} applies. Finally if $r+s\le164$ and $D\ge1149$, then $7(r+s)\le1148<D$; smaller $D$ are covered by the combined finite range.
\end{proof}

\begin{corollary}[Long-stem classification by a nearby prime]\label{cor:uniform-ladder-long-stem}
For odd $m,r,s$, even $\ell$, $1\le r\le s$ and $D\ge4000$, the graph $F_{m,\ell;r,s}$ is uniformly prime whenever
\[
 r+s\le49D/50,\qquad \ell-s\ge D/63+3.
\]
\end{corollary}
\begin{proof}
Choose $q$ as in the preceding proof, so $g=D-q<D/126+1$. If $h=g/2\le7$ use Theorem~\ref{thm:prime-boundary-scaffolds}. Otherwise $q>r+s+g-1$ because $r+s\le49D/50<D-2g+1$ for $D\ge4000$. Also $\ell-s\ge D/63+3>2g+1=4h+1$. Apply the first part of Theorem~\ref{thm:uniform-ladder-forks}.
\end{proof}

\section{Unrestricted odd-cycle stem and arm insertion}\label{nav:sec:odd-cycle-insertion}
The preceding ladder argument gives a lower terminal when the required rungs are available. We make the terminal condition explicit, construct a second ladder in which both leaves are prescribed, and combine the two layouts to remove all bounds on the arms, stem and cycle.

\begin{figure}[htbp]
\centering
\begin{tikzpicture}[font=\small,n/.style={circle,draw,fill=white,minimum size=7mm,inner sep=1pt}]
\foreach \i/\lab in {0/1153,1/1154,2/1155,3/1156}{\node[n] (u\i) at (1.45*\i,1.35) {\lab};}
\foreach \i/\lab in {0/24,1/25,2/26,3/27}{\node[n] (l\i) at (1.45*\i,0) {\lab};}
\draw[blue!75!black,very thick,->] (u0) to[bend left=27] node[above] {arm: difference $3$} (u3);
\draw[green!50!black,very thick,->] (l0)--(l1);
\draw[green!50!black,very thick,->] (l1)--(u1);
\draw[green!50!black,very thick,->] (u1)--(u2);
\draw[green!50!black,very thick,->] (u2)--(l2);
\draw[green!50!black,very thick,->] (l2)--(l3);
\node[anchor=east] at (-.45,1.35) {upper arm};
\node[anchor=east] at (-.45,0) {other path};
\node[below] at (2.18,-.35) {two skipped labels absorbed};
\end{tikzpicture}
\caption[Terminal-preserving detour on a prime-power ladder]{A local instance of the terminal detour with prime rung difference $q=1129$. The blue edge saves two arm steps. The green path uses both skipped labels, so no labels are lost.}
\label{fig:terminal-detours}
\end{figure}
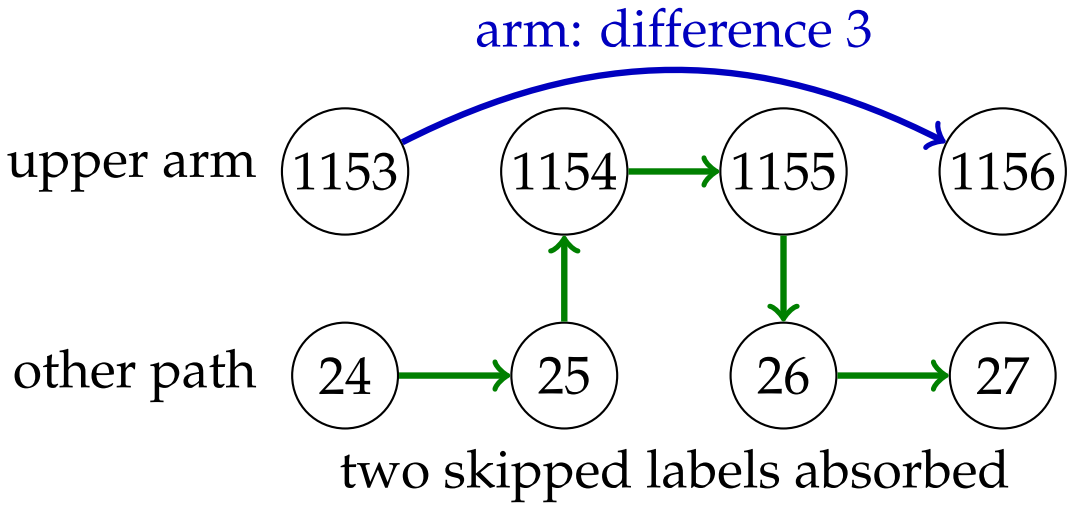

\begin{lemma}[Terminal detours on a prime-power ladder]\label{lem:two-terminal-detours}
Let $m\ge3$ be odd, $\ell\ge0$ even, $r,s\ge1$, $D=m+\ell$, and $N=D+r+s$. Suppose
\[
 q=D-2h=p^e,\qquad h\ge4,\quad p>r+s+2h-1,\quad s\ge h+9,
\]
where $p$ is prime. Let $k\ge12$ be even, $Q_k>N-1$, and suppose~\eqref{eq:uniform-ladder-size} holds. On an interval $[a,C]$ of order $N$ for which $a+r$ is odd and $p\nmid a+r$, the graph $F_{m,\ell;r,s}$ has a coprime labeling with the leaf on the $r$-arm at $a$ and the leaf on the $s$-arm at $C$.
\end{lemma}
\begin{proof}
Put $c=r+s+2h-1$, so $C=a+q+c$, and label the lower arm consecutively on $[a,a+r]$, with branch $x=a+r$. At most one rung index in $[0,c]$ is forbidden by $p\mid a+i$, and the rung at $r$ is good. Start the other arm with the rung from $x$ to the upper label $a+q+r$. Write $z=a+q+r-1$, which is odd.

If $Q_k\mid z$, detour at the beginning of the upper arm from $z+1$ through $z,z-1$ to $z+2$; the last edge has difference three and is coprime since $3\mid z$. Let $e_0=2$ in this case and $e_0=0$ otherwise. The traversed upper row is now to continue forward from column $j_0=r+e_0/2$. If $e_0=2$, the initial visit to the two additional labels increases the ordinary top-row path length by two. The new unused upper boundary $z-e_0$ is not divisible by $Q_k$.

We shorten the upper-row traversal by replacing some three-edge consecutive segments with a single edge of difference three. Choose $\delta\in\{0,1\}$ for which $3\nmid a+q+j_0+\delta$. Consider the $h+e_0/2+1$ candidate segments starting at
\[
 j_0+\delta+3j,\qquad 0\le j\le h+e_0/2.
\]
Their endpoint differences are three, and all are coprime. They have disjoint pairs of interior columns, and at most one of the pairs contains the forbidden rung index. Choose any $h+e_0/2$ of the other segments. The last possible endpoint is at most $r+3h+8\le c$, since $s\ge h+9$. Thus the upper arm can run to $C$ using these chosen jumps and consecutive edges elsewhere. Its length is exactly
\[
 1+(c-r)+e_0-2(h+e_0/2)=s.
\]
In particular both leaves receive the prescribed extremes.

The skipped interior pair of each chosen jump from column $j$ to column $j+3$ is assigned to the other path through the detour
\[
 a+j+1,\quad a+q+j+1,\quad a+q+j+2,\quad a+j+2.
\]
Replace the edge between the corresponding two consecutive low labels by this detour (Figure~\ref{fig:terminal-detours}). Both rungs are coprime by choice of the pair. All such detours are disjoint, and the local path from $x$ now reaches $v=a+c$. Its length is
\[
 t=(c-r)+2(h+e_0/2)=s+4h-1+e_0.
\]
The two arms and this path use all labels except
\[
 J=[a+c+1,z-e_0].
\]
Every path edge alternates parity, the branch is odd, and the upper endpoint of $J$ is odd and nonexceptional. The numerical assumption guarantees the disjointness of the low and high blocks, including the two-label reserve.

The final completion is the one used in Lemma~\ref{lem:lower-terminal-ladder}. If $\ell\ge t$, continue consecutively to the odd cycle root and use the odd interval of size $m$. Otherwise the root at depth $\ell$ is odd and every local path vertex is within distance $B=c+2$ of the nearer endpoint of $J$. Its number of labels is $M=D-s-4h-e_0$, and
\[
 M-1\ge D-s-4h-3\ge 4(B+2k)+2k.
\]
The two dyadic landings from the root towards $J$ used in that lemma are central odd vertices, one with its preceding label not divisible by $Q_k$. Its directed path to the lower endpoint of $J$ closes the cycle using the dyadic edge, without changing either arm or its terminal. This completes the labeling.
\end{proof}

\begin{lemma}[Three nearby prime choices]\label{lem:three-nearby-terminal-primes}
For every odd $D\ge1149$, either one of the arithmetic conditions of Theorem~\ref{thm:prime-boundary-scaffolds} holds, or there are three distinct odd primes $q<D$ such that, for each of them, with $h=(D-q)/2$ and $H=h+10$, one has
\[
 h\ge8,\qquad 2q>D-1,\qquad q>2H+2h-1,
\]
and some even $k\ge12$ satisfies
\[
 Q_k>D+2H-1,\qquad D\ge9H+12h+8+10k.
\]
\end{lemma}
\begin{proof}
For odd $1149\le D<4000$ take the three largest primes below $D$. If the nearest is at distance at most fourteen, Theorem~\ref{thm:prime-boundary-scaffolds} applies. Otherwise the exact prime and product check in Appendix Section~\ref{app:two-leaf-certificates} verifies the three choices with the least suitable even $k$; there are $118$ such values of $D$ and $354$ prime choices.

For $D\ge4000$ apply Lemma~\ref{lem:explicit-small-relative-prime} successively at $125(D-1)/126$ and then at $125(q-1)/126$ using the preceding chosen prime in place of $q$. The three applications are within the range of that lemma, and each new prime is strictly smaller than the preceding one. Each distance is less than $D/126+1$. Thus each chosen prime satisfies $D-q<D/42+3$, so $h<D/84+3/2$ and $H=h+10<D/84+23/2$. If any $h\le7$ the previous theorem applies. Otherwise $h\ge8$ for all three, and $2q>D-1$.

For $4000\le D\le10^{12}$ take $k=40$. Then $Q_{40}=3710369067405>D+2H-1$, and
\[
 9H+12h+8+10k
 < D/4+130+400<D .
\]
For $D>10^{12}$ take $k=2\lceil\sqrt D\rceil$, for which $Q_k>2k^2>D+2H-1$ and $10k\le20\sqrt D+20$. The same upper bound $D/4+130+10k<D$ follows. The resulting size inequality implies $q=D-2h>2H+2h-1$.
\end{proof}

\begin{theorem}[Complete classification of odd-cycle forks]\label{thm:odd-cycle-forks-complete}
For every odd $m\ge3$, every $\ell\ge0$ and all positive arm lengths $r,s$,
\[
 F_{m,\ell;r,s}\text{ is uniformly prime}
 \quad\Longleftrightarrow\quad
 \alpha(F_{m,\ell;r,s})\ge
 \left\lceil\frac{m+\ell+r+s}{2}\right\rceil.
\]
Equivalently, for even $\ell$ at least one arm is odd, and for odd $\ell$ the two arm lengths have the same parity.
\end{theorem}
\begin{proof}
Necessity and the stated parity conditions are Proposition~\ref{prop:two-leaf-alpha}. Odd stems are covered by Theorem~\ref{thm:odd-stem-complete}, so take even $\ell$ and admissible arms. If both arms are odd, odd-start intervals are already covered by Lemma~\ref{lem:odd-start-common}; consider even-start intervals in this case. For mixed arms, the full order is even, so a signed reflection may choose either starting parity. In every orientation below, the arm on the lower side is chosen to make its consecutive branch label odd.

For $D=m+\ell\le1148$ use Corollary~\ref{cor:odd-boundary-1148}. Otherwise use Lemma~\ref{lem:three-nearby-terminal-primes}, unless its first alternative applies, in which case we are done. If the arms have opposite parities, denote the even arm length by $v_e$. Choose one of the three prime choices for which
\[
 2h-2\notin\{v_e,r+s+1\}.
\]
This is possible because the three values of $h$ are distinct and at most two are excluded. For two odd arms choose any of the primes. Write $q,h,H,k$ for the resulting parameters. For each arm define its core length threshold to be the least integer of its own parity that is at least $h+9$. Both thresholds are between $h+9$ and $H=h+10$. Call an arm large if it meets its threshold, and small otherwise. Any core using a small arm as it stands and a large arm shortened to its threshold has both lengths at most $H$; it satisfies the prime-base, primorial and size hypotheses of Lemmas~\ref{lem:lower-terminal-ladder} and~\ref{lem:two-terminal-detours}.

\emph{Both arms large.} Choose which arm is lower so that the lower starting label plus its length is odd; with mixed arms exactly one order works, and with two odd arms either order works since the start is even. Shorten both arms to their thresholds by deleting an even number of labels from each respective interval end. The resulting branch parity is unchanged. Its reflected orientation also has an odd branch when the arm roles are exchanged: for two odd arms the order is odd and both starts are even; for mixed arms the order is even and the starting parity changes. The two physical candidate branch labels are $a_0+u$ and $C_0-v$, where $u,v$ are the lower and upper core lengths in the first orientation and $[a_0,C_0]$ is its interval. Their difference is $D-1$. Since $q$ is odd, $q<D$ and $2q>D-1$, it does not divide $D-1$. Thus at least one orientation has a good branch rung. The upper core arm has length at least $h+9$, so Lemma~\ref{lem:two-terminal-detours} supplies both terminals. Restore the removed labels consecutively at the respective ends, using Lemma~\ref{lem:two-leaf-terminal} or its immediate consecutive-extension argument.

\emph{Exactly one arm large.} Let the short arm length be $u$, the long arm length be $L$, and the long-arm threshold be $v$. Choose the signed full interval $[a,C]$ so that $a+u$ is odd, viewing the short arm as lower and the long arm as upper. If $q\nmid a+u$, remove $L-v$ labels from the upper end and use Lemma~\ref{lem:two-terminal-detours} with arms $(u,v)$, then restore the long arm consecutively.

If $q\mid a+u$, instead reflect the full interval and put the long arm on the lower side. Remove $L-v$ lower labels, so the core starts at
\[
 a'=-C+L-v,
\]
has lower arm $v$ and upper arm $u$, and ends at $-a$. Its consecutive branch label is $a'+v=-C+L$, which is odd by the parity of the full order and the arm lengths. Modulo $q$ we have
\[
 a'\equiv-(v+2h-1)\pmod q,
\]
because $C=a+D+u+L-1$ and $q\mid a+u$. The forbidden rung index in $[0,c']$, with $c'=v+u+2h-1$, is therefore $v+2h-1$. It is neither the branch index $v$ nor the final ladder index $c'$. Equality with the first ladder index $d'=v+u+1$ would require $u=2h-2$, which is impossible if $u$ is odd and was excluded when $u$ is even. Lemma~\ref{lem:lower-terminal-ladder} consequently applies and prescribes the lower terminal of the long core. Restore its removed labels consecutively and undo the signed reflection. No prescribed terminal is needed on the short arm.

\emph{Both arms small.} Both lengths are already at most $H$. It suffices to apply the lower-terminal ladder with no need to extend either arm. For two odd arms the forbidden index can be made even by reflection as in Theorem~\ref{thm:uniform-ladder-forks}; the branch and the two ladder endpoints are odd indices and hence good.

For mixed arms orient the full interval to start even, put the odd arm of length $u$ lower and the even arm of length $v=v_e$ upper. Put $c=u+v+2h-1$ and $d=u+v+1$, both even. If there is no forbidden index the lemma applies directly. Otherwise write $i_*$ for it. If $i_*$ is odd, the indices $d,c$ are good. If the branch index $u$ is bad, reflect: the new forbidden index $c-i_*$ is odd, the new branch index $v$ is even, and $d,c$ are still good. The new signed start is odd and the branch is odd. If $i_*$ is even, the original branch is good; only $i_*=d$ or $c$ can prevent applying the lemma. In the latter case reflect to make the forbidden index zero, which is none of the three critical indices. In the former case reflection gives forbidden index $c-d=2h-2$. It is less than $c$ and is neither the new branch index $v_e$ nor $d=r+s+1$, by the prime choice. In every case a suitable orientation gives the three good rungs, so the lower-terminal lemma completes the labeling. This exhausts all admissible arm pairs and proves sufficiency on every interval.
\end{proof}

\subsection{Stem insertion without a cycle-to-stem size ratio}
The large-stem argument simplifies on the remaining odd-cycle parities. The cycle and both arms can use consecutive blocks, and reserving just two stem vertices avoids the only possible conflict at the inner boundary.

\begin{theorem}[Sublinear stem dominance for odd forks]\label{thm:sublinear-odd-stem}
Let $m,r,s$ be odd and $\ell\ge2$ even in $F_{m,\ell;r,s}$, of order $N$. Then the graph is uniformly prime under either of the following hypotheses:
\begin{enumerate}
\item $N\ge10^{11}$ and $\ell\ge N/1210$;
\item $\ell\ge C N^{0.525}$ for sufficiently large $N$, with an absolute constant $C$.
\end{enumerate}
\end{theorem}
\begin{proof}
Consider an even-start interval of odd order $N$ and order $r\le s$; odd starts are already covered. In a signed orientation of the interval use the first $r+s+1$ labels consecutively on the path between the leaves, giving odd branch $x=a+r$. Put the cycle on the following odd-start block of order $m$ with its attachment at the last label. Follow it by a reserve of $e=0$ or $2$ consecutive stem vertices. The remaining interval $J=[b,c]$ of $t=\ell-1-e$ labels has even endpoints; the cycle or reserve is adjacent to $b-1$. Let $k\ge12$ be even with $Q_k>N-1$. A jump from $x$ to an even label $y=x+q$ in $J$, centrally placed with margins at least $2k$, is available in the difference window
\[
 I_e=[m+s+1+e+2k,\,N-1-r-2k].
\]
The window length is $\ell-2-e-4k$.

There is at most one exceptional label $z$ divisible by $Q_k$. If $z$ is an extreme, take that end for the consecutive arms core. The branch is not an extreme, and $b,c$ are nonexceptional. If $z$ is odd and interior, the two possible physical branch labels $a+r$ and $a+N-1-r$ are distinct (as $2r<N-1$), and $b,c$ are even. Choose an orientation with $x\ne z$. If $z$ is even and interior, $x$ is automatically different and the two choices of $e$ give different boundaries $b$, so choose $b\ne z$. In every case $c$ is nonexceptional. If $z$ is absent both orientations with $e=0$ are available.

Suppose $z$ is absent and there are two different primes exceeding $\sqrt N$ in $I_0$. The two branch labels cannot both be divisible by both primes: their difference is less than $N$. Select an orientation and a coprime prime jump. Otherwise, when $z$ exists, set $\Delta=|x-z|$ and seek two distinct odd jumps $q$ in $I_e$ whose prime factors are below $k$ and coprime to $\Delta$. They are coprime to $x$ because their factors divide $z$, and at least one avoids $y-1=z$. The directed path of Lemma~\ref{lem:directed-central-path} traverses $J$ from $y$ to $b$. The consecutive edge to $b-1$ completes the stem, using exactly $t+e+1=\ell$ edges.

For hypothesis 1 take
\[
 P=\max\{3300,N^{1/3},8N/\ell\},\qquad
 k=2\left\lceil\tfrac12\max\{100,2\lceil\log(2N)\rceil,N/P,2P\}\right\rceil .
\]
Since $\ell\ge N/1210$, we have $k\le\ell/8+2$ (check $2P\le\ell/8$, $N/P\le\ell/8$, and the logarithmic terms). Lemma~\ref{lem:strong-primorial-k} applies by its monotone estimate. The length of each $I_e$ is at least $\ell/2-12$. In the absence of $z$, its lower endpoint is greater than $\sqrt N$ because $k\ge\max(N/P,2P)$. Two primes are supplied by Dusart's bound $G=N/(25\log^2 N)$ on prime gaps starting at $x_0\le N$, using Bertrand below $4\cdot10^6<G$. In fact $2G<\ell/2-12$ for $N\ge10^{11}$ and $\ell\ge N/1210$.

If $z$ exists, three applications of Lemma~\ref{lem:explicit-small-relative-prime} provide three primes in $(P,(126/125)^3P]$, whose product exceeds $N$. Choose one $p\nmid\Delta$, with $p<2P\le k$. Divide two disjoint halves of $I_e$ (separated by one unit) by $p$. Each divided interval has length at least
\[
 \frac{\ell/4-7}{(126/125)^3 P}>\frac{\ell}{4.1P}.
\]
We verify $2^{\omega_{\rm p}(2\Delta)}<\ell/(4.1P)$. For at most eleven distinct factors this follows from $2^{11}=2048$ and
\[
 \frac{\ell}{4.1P}\ge
 \min\left\{\frac{N}{4.1\cdot1210\cdot9680},
              \frac{N^{2/3}}{4.1\cdot1210}\right\}>2048
 \quad(N\ge10^{11}).
\]
For $j\ge12$ distinct factors, $N>\prod_{i=1}^j p_i/2$ on writing $p_i$ for successive primes including two. At $j=12$ the product is $7420738134810$, and $N^{1/3}>9680$, hence $P=N^{1/3}$. At that threshold $N^{2/3}/(4.1\cdot1210)>2^{12}$; induction uses $p_{j+1}^{2/3}>2$. Kanold therefore supplies an odd integer $v$ coprime to $2\Delta$ in each divided interval. The jumps $q=pv$ have all factors below $k$, since $v\le(N-1)/p<N/P\le k$. They have the two required distinct magnitudes.

For hypothesis 2 take $k=2\lceil3\sqrt N\rceil$. The length of $I_e$ is at least $\ell/2$ for sufficiently large $N$. The lower endpoint exceeds $\sqrt N$, and Baker--Harman--Pintz supplies two primes when $C$ is sufficiently large. If $z$ exists, use three primes in $(\sqrt N/4,\sqrt N/2)$ by Nagura, selecting $p\nmid\Delta$ because their product exceeds $N$. Divide two disjoint subwindows of length at least $\ell/5$ by $p$, giving length at least $2\ell/(5\sqrt N)$. For every $\epsilon>0$, the elementary primorial product bound gives $2^{\omega_{\rm p}(2\Delta)}=O_\epsilon(N^\epsilon)$: separate the finitely many primes below $2^{1/\epsilon}$ and bound each remaining factor two by $p^\epsilon$. Choose $\epsilon=0.02<0.025$. Kanold gives distinct odd jumps $pv$ as above, with $v<4\sqrt N<k$. This proves the second hypothesis as well.
\end{proof}

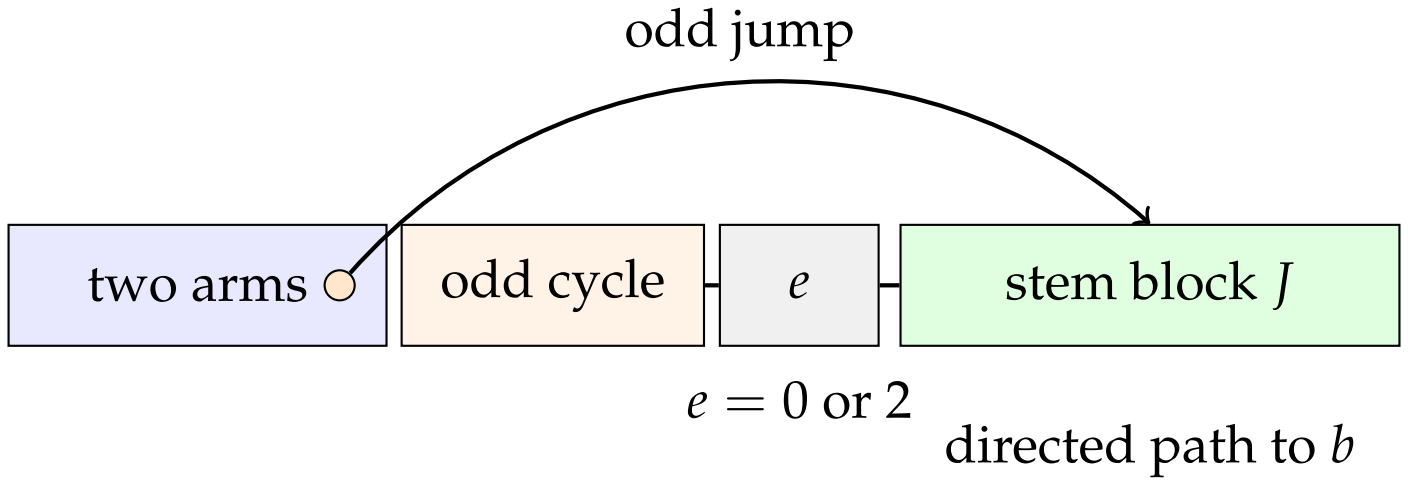
\begin{figure}[htbp]
\centering
\begin{tikzpicture}[font=\small,box/.style={draw,minimum height=8mm,align=center}]
\node[box,fill=blue!9,minimum width=2.5cm] (H) at (0,0) {two arms};
\node[circle,draw,fill=orange!20,inner sep=2pt] (x) at (.94,0) {};
\node[box,fill=orange!10,minimum width=2cm] (O) at (2.35,0) {odd cycle};
\node[box,fill=gray!12,minimum width=1.05cm] (R) at (3.98,0) {$e$};
\node[box,fill=green!12,minimum width=3.3cm] (J) at (6.3,0) {stem block $J$};
\draw[->,thick] (x) to[bend left=45] node[above] {odd jump} (J.north);
\draw[thick] (O.east)--(R.west);\draw[thick] (R.east)--(J.west);
\node[align=center,below] at (3.98,-.5) {$e=0$ or $2$};
\node[below] at (6.3,-.78) {directed path to $b$};
\end{tikzpicture}
\caption[Stem insertion with a two-label reserve]{Theorem~\ref{thm:sublinear-odd-stem} allows a long stem even if the cycle is much longer. Reserving zero or two stem labels varies the boundary $b$ without changing its parity, and the root of the cycle is attached consecutively through the reserve.}
\label{fig:stem-reserve-odd}
\end{figure}

\subsection{Linear dominance for odd cycles with two odd arms}
\begin{theorem}[Linear cycle and stem dominance]\label{thm:linear-odd-cycle-stem}
Let $m$ be odd, $\ell>0$ even, and $r,s$ odd. The fork $F_{m,\ell;r,s}$ is uniformly prime if either
\[
\begin{split}
 m-1&\ge\max\{10^6,12(\ell+r+s+1)\},\\
 \ell-1&\ge\max\{10^6,12(m+r+s+1)\}.
\end{split}
\]
\end{theorem}
\begin{proof}
Odd-start intervals are already covered by the universal graft theorem, using the cycle first. Consider an even-start interval, of odd order $N$. Let $t$ be the number of new labels ($m-1$ in the cycle case or $\ell-1$ in the stem case), and $M=N-t$ the core order. Set $k=2\lceil3\sqrt N\rceil$. Then
\[
 N\le13t/12,\quad 2k\le t/80,\quad Q_k>k(N-1).
\]
The middle inequality follows from $t\ge10^6$ and $12\sqrt{13/12}/1000+4/10^6<1/80$, and the last from Lemma~\ref{lem:strong-primorial-k}. There is at most one exceptional label $z$ divisible by $Q_k$.

We use either signed orientation of the interval, placing the core at the initial end. The two extended core blocks of size $M+1$ are disjoint. If $z$ exists and is interior, take the orientation in which the extended core avoids it; if $z$ is an extreme, take that end for the core. In the constructions below the core has an odd root $x$, never equal to an even extreme, so $x\ne z$ whenever $z$ exists. The initial label $b$ of the remaining block and its far endpoint $C$ are nonexceptional. If $z$ is absent both orientations are available.

We need an odd coprime jump $q\in[t/2,19t/20]$. If $z$ is absent, two distinct primes in this interval follow by successive applications of Nagura (starting at $t/2$). Their product exceeds $N-1$; the root labels in the two disjoint cores cannot both be divisible by both primes. Select an orientation and a coprime jump. No neighbor exclusion is then needed.

If $z$ exists, put $\Delta=|x-z|\in[1,N-1]$. Three distinct primes in $(\sqrt N/4,\sqrt N/2)$ follow by three successive Nagura applications. Their product exceeds $N$, so one, say $p$, does not divide $\Delta$. In each of the disjoint windows $[t/2,7t/10]$ and $[3t/4,19t/20]$, the interval divided by $p$ has length exceeding $2t/(5\sqrt N)>\sqrt N/3$. We have
\[
 2^{\omega_{\rm p}(2\Delta)}\le \sqrt N/3.
\]
Indeed, up to eight distinct prime factors the left side is at most $256$; for nine or more use $2N>\prod_{i=1}^{j}p_i$, with $p_i$ now the successive primes including two. At $j=9$ the product is $223092870$, and induction uses $p_{j+1}>4$. Kanold supplies an odd integer $v$ coprime to $2\Delta$ in each divided window. Both $p$ and $v$ are below $k$ (in particular $v<3.8\sqrt N$). Thus every prime factor of $q=pv$ divides $z$ but not $\Delta$, giving $\gcd(x,q)=1$. We have two distinct choices, permitting exclusion of $x+q-1=z$.

\emph{Stem insertion.} Take $M=m+r+s+1$, and label the path between the two leaves consecutively on the first $r+s+1$ labels, with branch $x=a+r$ odd. Immediately afterward put the odd cycle on its odd-start interval, rooted at its last label $b-1$. The remaining block $[b,C]$ of $t=\ell-1$ labels has even endpoints. The jump chosen above enters it at $y=x+q$ even. Since $b-x\le M\le t/12$, both endpoint margins exceed $2k$. The directed path of Lemma~\ref{lem:directed-central-path} joins $y$ to $b$ covering the block, with $Q_k\nmid y-1$ and $Q_k\nmid C$. Join $b$ to $b-1$. These edges form the stem of length $t+1=\ell$.

\emph{Cycle insertion.} Take $M=\ell+r+s+1$. The core is precisely the tripod of Theorem~\ref{thm:strict-parity-tripod}, whose even-leg terminal is the cycle root $x$, odd. The unused block $[b,C]$ starts odd and ends even. Put $h=\lfloor 2t/5\rfloor$ and split it at $b+h$, into $P=[b,b+h-1]$ and $S=[b+h,C]$. Let $B=M+2k$. There are two powers of two in $[B,4B]$; since $4B+2k=4M+10k\le19t/48< h$, both jumps from $x$ land centrally in $P$, at odd labels. Choose one with landing $w$ satisfying $Q_k\nmid w+1$. By the reflected directed-path lemma (the far endpoint $b$ is odd and nonexceptional), traverse $P$ from $w$ to its upper endpoint. For the far jump $q$ already chosen, $y=x+q$ lies centrally in $S$ since $M+h+2k<t/2$ and $q\le19t/20$. It is even, so the directed-path lemma traverses $S$ from $y$ to its lower endpoint. Join the two inward endpoints, which are consecutive. The two jumps and these paths make an $m=t+1$ cycle at $x$. Every edge is coprime and every label occurs once. This proves both assertions.
\end{proof}

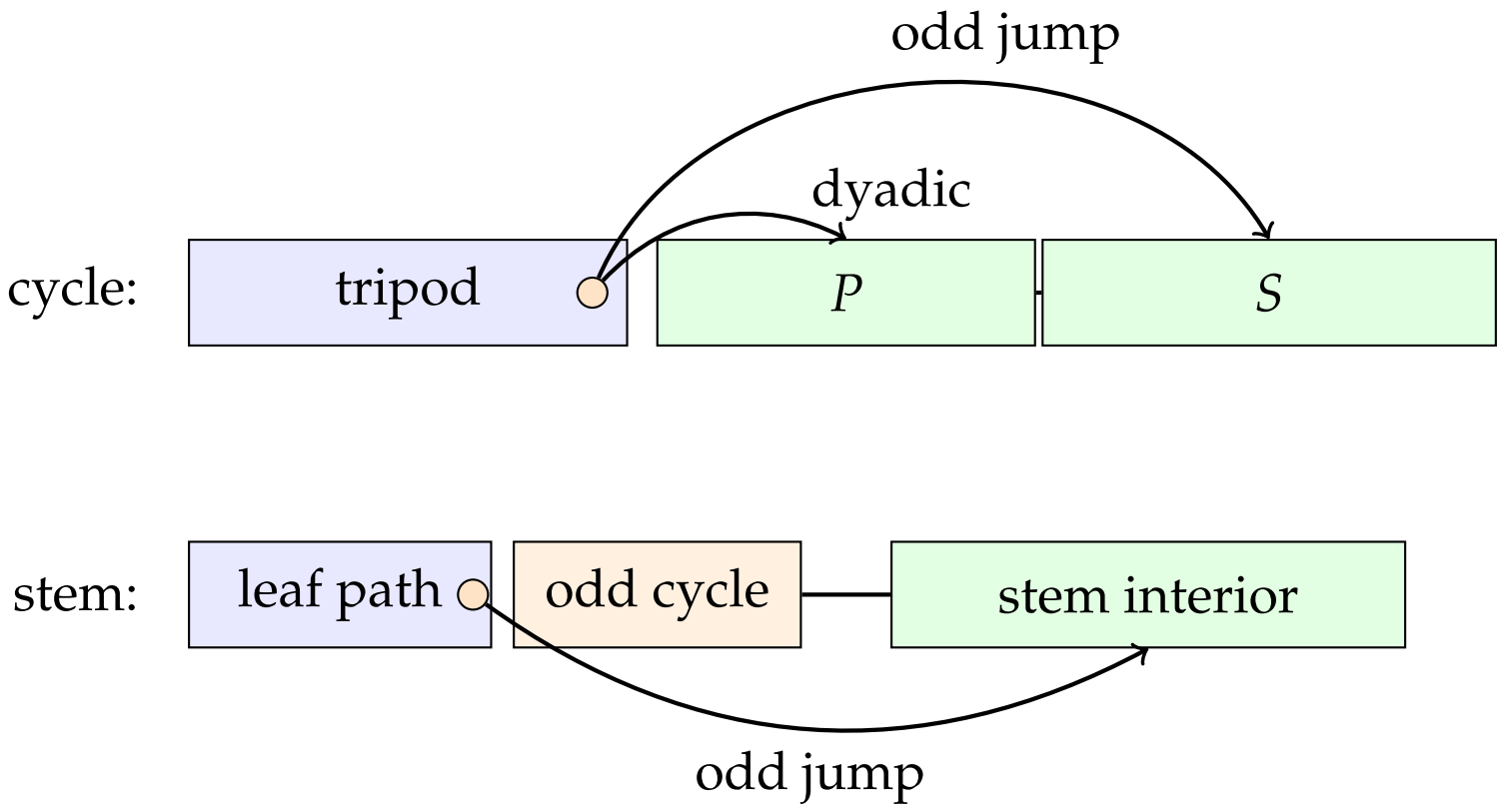
\begin{figure}[htbp]
\centering
\begin{tikzpicture}[font=\small,box/.style={draw,minimum height=7mm,align=center},root/.style={circle,draw,fill=orange!22,inner sep=2pt}]
\node[box,fill=blue!9,minimum width=2.9cm] (A) at (0,1) {tripod};
\node[root] (x) at (1.22,1) {};
\node[box,fill=green!11,minimum width=2.5cm] (P) at (2.9,1) {$P$};
\node[box,fill=green!11,minimum width=3cm] (S) at (5.7,1) {$S$};
\draw[->,thick] (x) to[bend left=37] (P.north);
\node[above] at (3.2,1.34) {dyadic};
\draw[->,thick] (x) to[bend left=63] node[above,pos=.6] {odd jump} (S.north);
\draw[thick] (P.east)--(S.west);
\node[anchor=east] at (-1.65,1) {cycle:};
\node[box,fill=blue!9,minimum width=2cm] (F) at (-.45,-1) {leaf path};
\node[root] (v) at (.43,-1) {};
\node[box,fill=orange!12,minimum width=1.9cm] (O) at (1.65,-1) {odd cycle};
\node[box,fill=green!11,minimum width=3.4cm] (R) at (4.9,-1) {stem interior};
\draw[->,thick] (v) to[bend right=32] node[below] {odd jump} (R.south);
\draw[thick] (O.east)--(R.west);
\node[anchor=east] at (-1.65,-1) {stem:};
\end{tikzpicture}
\caption[Linear dominance constructions for odd forks]{Interval-block schematic of Theorem~\ref{thm:linear-odd-cycle-stem}. The cycle insertion uses two disjoint paths through $P,S$ whose adjacent extreme labels are joined; stem insertion joins one directed path to the odd-cycle block. Orange dots denote odd attachment labels.}
\label{fig:linear-odd-forks}
\end{figure}

\chapter{Simultaneous structural paths}\label{nav:chap:simultaneous-paths}

\section{Simultaneous cycle arcs and cycles with short arms}\label{nav:sec:simultaneous-arcs}
The preceding two-ended insertion theorem treats one long cycle arc by retaining the other in the core. To handle two comparable long arcs, we instead retain two disjoint cores, consisting of the arms, their cycle roots, and a short initial segment of one arc at each root. Each such core is a path. The two arc insertions use four consecutive label blocks, and the short reserved segments allow the parities of their endpoints to be controlled independently.

\subsection{Path cores with two accessible attachment vertices}

\begin{figure}[htbp]
\centering
\begin{tikzpicture}[font=\small,n/.style={draw,rounded corners=3pt,fill=white,inner sep=4pt,minimum height=7mm}]
\node[n] (a) at (.15,0) {$a$};
\node[n] (b) at (2.25,0) {$a+r-1$};
\draw (a)--(.65,0);\node at (.97,0) {$\cdots$};\draw (1.3,0)--(b);
\node[n,fill=blue!10] (x) at (4.55,0) {$a+r+1$};
\draw[blue!70!black,thick] (b)--node[above] {$2$} (x);
\path[draw,rounded corners=3pt,fill=green!7] (5.8,-.38) rectangle (8.7,.38);
\node at (7.25,.12) {alternating path};
\node at (7.25,-.15) {in an even block};
\draw (x)--(5.8,0);
\node[n,fill=orange!14] (w) at (9.45,0) {$w$};\draw (8.7,0)--(w);
\node[below] at (.15,-.53) {even leaf};
\node[below] at (4.55,-.53) {odd near root};
\node[below] at (9.45,-.53) {even far root};
\end{tikzpicture}
\caption[Repairing the parity at an exceptional even outer label]{For even arm length $r$, the arm uses the first $r$ labels. Opening the following even cycle block at $a+r+1$ supplies an odd attachment label through a difference-two edge, and the stub tip $w$ can receive either of two even labels.}
\label{fig:arc-core-parity-repair}
\end{figure}
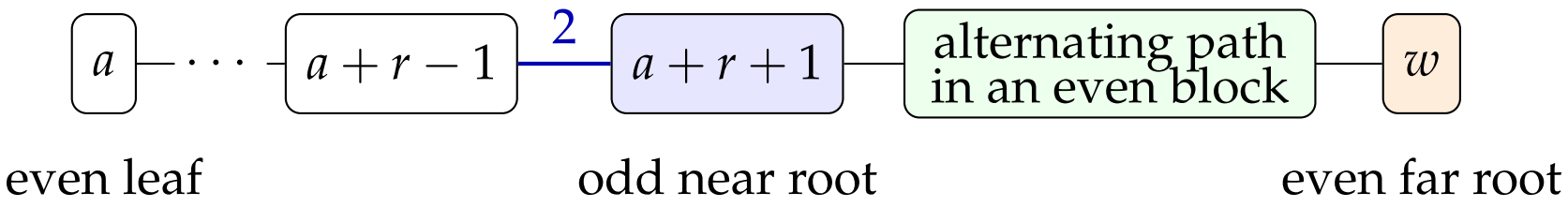

\begin{lemma}[Two attachment labels on a buffered arm]\label{lem:buffered-arm-access}
Let $r\ge1$, let $k\ge12$ be even, and choose an integer $e\ge k$ so that $n=r+e+1$ has the same parity as the signed starting label $a$. On the interval $[a,a+n-1]$ consider a path from its arm leaf to a stub tip, with the original attachment vertex at distance $r$ from the leaf and the stub of length $e$ following it. The attachment vertex and stub tip are the two specified vertices.

Suppose there is at most one multiple $z$ of $Q_k$ in the interval, and its last label is not such a multiple. Designate either specified vertex as the near root and the other as the far root. If the interval does not start at an even multiple of $Q_k$, then there is a coprime labeling with the following properties:
\begin{enumerate}
\item the near root is odd;
\item the far root is odd, except when $a$ and $r$ are both even, in which case it is even;
\item both roots avoid $z$ if it exists, and at least two different far-root labels are obtainable with the same properties.
\end{enumerate}
If the interval starts at an even multiple of $Q_k$, the same conclusions hold when $r$ is even, for either designation. When $r$ is odd, designate the original attachment as the near root and the stub tip as the far root; consecutive labels have the required parities and avoid $z$, and changing $e$ by two changes the far-root label.
\end{lemma}
\begin{proof}
First suppose $a$ is even and is not exceptional. Then $n$ is even. Its interval has a Hamiltonian cycle since neither endpoint is divisible by $Q_k$, hence neither is divisible by $Q_n$ (as $n\ge k$). A Hamiltonian cycle of an even interval alternates parity. Rotate and open it to give any odd label to the designated near root. The other root, at distance $e$, has the same parity if $e$ is even and opposite parity if $e$ is odd. As $r+e+1$ is even, this proves the far parity rule. There are $n/2$ rotations with the required near parity, and each specified vertex can receive $z$ in at most one of them. At least $n/2-2\ge4$ choices remain, with distinct far-root labels.

If $a$ is odd, $n$ is odd and its interval is Hamiltonian. The cycle has precisely one odd--odd edge. Delete that edge temporarily and number the vertices along the resulting alternating path from $0$ to $n-1$, so the even indices are odd labels. We need two odd vertices separated by $e$ edges in some direction around the original cycle. If $e$ is even, $r$ is even and at least two. The pairs of indices $(0,e)$ and $(2,e+2)$ are disjoint, as $e\ge12$ and $e+2\le n-1$. At least one pair avoids $z$. If $e$ is odd, the pairs
\[
 (n-1-2i,e-1-2i),\qquad 0\le i\le(e-1)/2,
\]
are joined by $e$ steps in the forward cyclic direction across the odd--odd edge. There are at least six such pairs, and a vertex occurs in at most two, so one pair avoids $z$. Either orientation of the selected segment can be used to assign its endpoints to the near and far roots: rotate and open the cycle with that segment occupying the final $e$ edges of the core path. In particular each root is odd and the far root can receive either of two distinct labels.

Now suppose $a=z$ is even, where the actual arm leaf will receive $a$. If $r$ is odd, $e$ is even and consecutive increasing labels give odd labels at both specified vertices. The stub tip $a+r+e$ varies with $e$ and the attachment $a+r$ does not equal $z$.

If $r$ is even, $e$ is odd. When the stub tip is the near root, consecutive labels give its odd label and the far root $x=a+r$ even. For $r\ge4$, the local five-label reversal from Lemma~\ref{lem:root-reversal} changes $x$ by two without changing either leaf label: the reversal and its boundaries lie in the consecutive path, and $e\ge12$. If $r=2$, reverse the three-label block $a+2,a+3,a+4$. Its two boundary differences are three, coprime because $3\mid a$ and their lower labels are $a+1,a+2$. This supplies a second even far-root label. In both constructions $a$ never labels a specified vertex.

When the original attachment is the near root, reserve the first $r$ labels for the arm, in increasing order from $a$ to $a+r-1$ odd. The remaining block $[a+r,a+n-1]$ has even length $e+1\ge k$ and neither endpoint divisible by $Q_k$, so it has a Hamiltonian cycle. Begin a path through that cycle at $a+r+1$ odd, joining to $a+r-1$ by the difference-two edge. This first label of the new block labels the original attachment; the stub tip receives one of its two cycle neighbors, depending on which direction is traversed. Both possible tip labels are even, distinct, and different from $z$. Figure~\ref{fig:arc-core-parity-repair} shows this repair. This proves all the assertions.
\end{proof}

\subsection{The four-block construction}

\begin{figure}[htbp]
\centering
\begin{tikzpicture}[font=\small]
\draw[fill=blue!10] (0,0) rectangle (1.55,1);
\draw[fill=green!12] (1.55,0) rectangle (3.35,1);
\draw[fill=green!12] (3.35,0) rectangle (5.15,1);
\draw[fill=orange!14] (5.15,0) rectangle (6.95,1);
\draw[fill=orange!14] (6.95,0) rectangle (8.75,1);
\draw[fill=blue!10] (8.75,0) rectangle (10.3,1);
\node at (.775,.78) {left core};\node at (9.52,.78) {right core};
\node at (2.45,.78) {$P_1$};\node at (4.25,.78) {$Q_1$};
\node at (6.05,.78) {$P_2$};\node at (7.85,.78) {$Q_2$};
\foreach \x in {2.4,4.25,6.1,7.9}{\fill (\x,.29) circle (1.8pt);}
\foreach \x in {3.3,3.4,6.9,7.0}{\fill (\x,.29) circle (1.8pt);}
\draw[very thick] (3.3,.29)--(3.4,.29);\draw[very thick] (6.9,.29)--(7,.29);
\draw[->,green!50!black,thick] (2.5,.29)--(3.12,.29);
\draw[->,green!50!black,thick] (4.15,.29)--(3.6,.29);
\draw[->,orange!85!black,thick] (6.2,.29)--(6.73,.29);
\draw[->,orange!85!black,thick] (7.8,.29)--(7.17,.29);
\draw[->,blue!70!black,thick] (.8,1.05) to[bend left=23] node[above] {near} (2.4,1.05);
\draw[->,blue!70!black,thick] (9.5,1.05) to[bend right=23] node[above] {near} (7.9,1.05);
\draw[->,blue!70!black,thick] (.95,-.08) to[bend right=20] node[below] {far} (6.1,-.08);
\draw[->,blue!70!black,thick] (9.35,-.08) to[bend left=34] node[below] {far} (4.25,-.08);
\node[below] at (3.35,0) {arc 1};\node[below] at (6.95,0) {arc 2};
\end{tikzpicture}
\caption[Four directed blocks for two long cycle arcs]{The left and right cores each have a near and a far root. The directed paths inside $P_1,Q_1$ meet at a consecutive joining edge, as do the paths inside $P_2,Q_2$. The green and orange pairs represent the two separate cycle arcs.}
\label{fig:simultaneous-arc-blocks}
\end{figure}
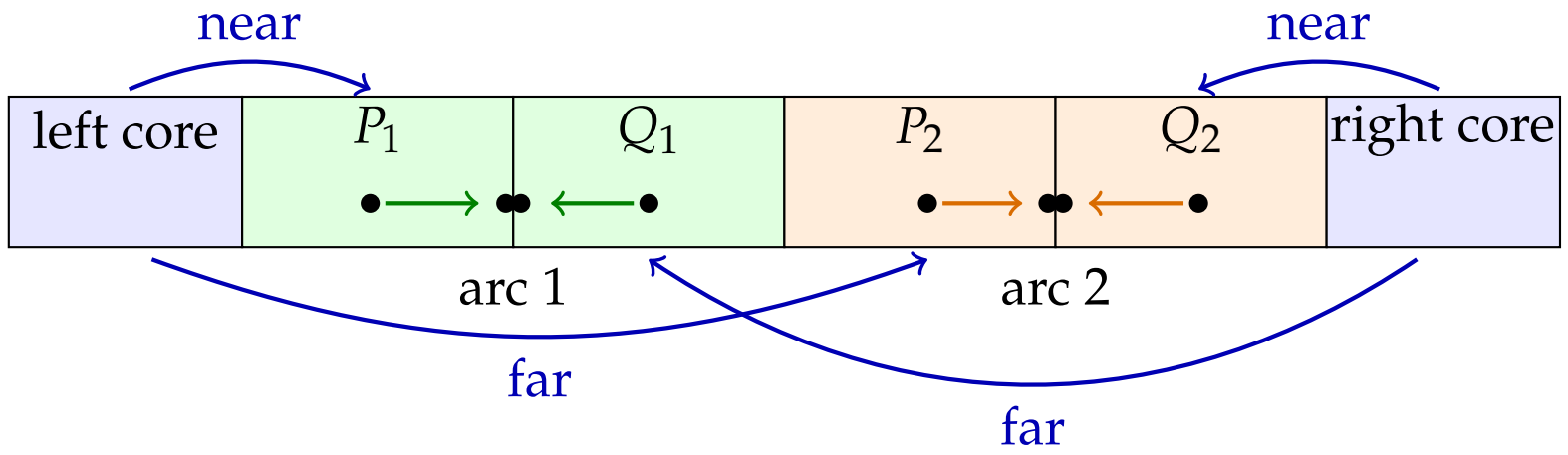

\begin{theorem}[Simultaneous insertion of both cycle arcs]\label{thm:simultaneous-cycle-arcs}
Let $A_{m,d;r,s}$ have arc lengths $D_1=d$, $D_2=m-d$, or the reverse ordering. Put
\[
 N=m+r+s,\quad h=\min(D_1,D_2),\quad R=\max(D_1,D_2),\quad q=\max(r,s).
\]
For some even $k\ge12$, set
\[
 A=q+k+6,\quad B=A+2k,\quad W=2k+11,\quad J=\left\lfloor\frac{h-W}{2}\right\rfloor.
\]
Suppose the following conditions hold:
\begin{equation}\label{eq:simultaneous-arc-conditions}
 \begin{gathered}
 Q_k>k(N-1),\qquad kB\le J-2k,\\
 [D_i+B,D_i+J-W-2k]\text{ contains four distinct primes for }i=1,2.
 \end{gathered}
\end{equation}
Then $A_{m,d;r,s}$ is uniformly prime if and only if
\[
 \boxed{\quad m\text{ is even, or at least one of }r,s\text{ is odd}.\quad}
\]
Equivalently, uniform primality is characterized by $\alpha(G)\ge\lceil N/2\rceil$ under~\eqref{eq:simultaneous-arc-conditions}.
\end{theorem}
\begin{proof}
Necessity follows from Proposition~\ref{prop:two-leaf-alpha}. Assume the admissible parities. Write the full interval as $[a,C]$, with $C=a+N-1$, and let $z$ denote its unique multiple of $Q_k$ if it has one.

At the left end reserve a core of order $n_L=r+e+1$ consisting of the left arm and a stub of $e$ edges along one arc. At the right end reserve a core of order $n_R=s+f+1$ consisting of the right arm and a stub of $f$ edges along one arc. Use the left signed interval starting at $a$, and for the right core use signed reflection starting at $-C$. Each of $e,f$ is chosen among the three integers of its required parity in $[k,k+5]$, with $n_L\equiv a$ and $n_R\equiv C\pmod2$. Thus both core orders are at most $A$.

The left near root will connect to arc 1, and its far root to arc 2; the right near root will connect to arc 2 and its far root to arc 1. Use Lemma~\ref{lem:buffered-arm-access} to prescribe odd near roots. The far parity is odd except when the corresponding signed start and arm length are both even. It is impossible that both far roots are even: this would imply that $a,C,r,s$ are all even, so $N$ and $m$ are odd and both arms even, contrary to admissibility. If a far root is even, its stub length has odd parity, because its core starts even, has even order, and its arm length is even.

Let $\lambda=1$ mean that the left stub is on arc 2 (the far arc for that core), and $\lambda=0$ that it is on arc 1. Similarly $\rho=1$ means that the right stub is on arc 1 and $\rho=0$ that it is on arc 2. Removing the reserved stubs leaves internal arc lengths
\[
 t_1=D_1-1-(1-\lambda)e-\rho f,\qquad
 t_2=D_2-1-\lambda e-(1-\rho)f.
\]
Both lie between $D_i-W$ and $D_i-1$. Use the interval between the two cores for these arc labels, of first and last labels $b=a+n_L$, $c=C-n_R$, respectively, both even. The boundary at the second arc is
\[
 g=b+t_1=a+r+D_1+\lambda e-\rho f.
\]
We need the left far root odd if $g$ is even and the right far root odd if $g-1$ is even. If both far roots are odd, choose both stubs far ($\lambda=\rho=1$). Otherwise the side with the even far root has an odd stub length, so choosing that stub near or far controls the parity of $g$. Both choices are permitted by Lemma~\ref{lem:buffered-arm-access}, even when that signed start is exceptional and even. The other side may have an even or odd stub length. If it is even, choose that stub far, as its designation does not affect the parity of $g$. If it is odd, there is a choice satisfying the parity requirement with at least one far stub: if the solution with both stubs near were used, toggling both preserves the parity of $g$. In the case of an exceptional even outer label and odd arm length, that side has an even stub length and we have chosen its stub far, as required by the lemma. These choices fix all parity requirements.

Next choose the lengths $e,f$ within their respective three-element sets so that none of $b,b-1,c,c+1,g,g-1$ equals $z$. If no exceptional label exists, or it is an outer endpoint, the specified labels are already nonexceptional (they lie strictly between the outer endpoints). Otherwise, first choose the stub length on one side to avoid the corresponding pair $b,b-1$ or $c,c+1$. At most one choice is excluded because the two labels have opposite parity and the choices move them by two. Choose last a side whose stub is far, so $g$ changes by two when this length changes by two. Its pair of outer-boundary labels excludes at most one choice, and $g,g-1$ exclude at most one more. Three choices suffice. These adjustments preserve all parities. For an exceptional even outer label with odd arm length, keep the three candidate lengths on that side available until choosing its far root; none is excluded in this outer-endpoint case.

We now choose the actual core labelings. For each far jump take the four available primes from the interval in~\eqref{eq:simultaneous-arc-conditions} with $i=1$ for the left core and $i=2$ for the right core. They are all greater than $A$. Use the two distinct possible far-root labels in Lemma~\ref{lem:buffered-arm-access}; in the exceptional-even, odd-arm case, take two distinct stub lengths as just described to obtain two distinct far-tip labels. The two labels differ by less than $A$ (including this last case). No prime in the selected set can divide both labels. Hence at least one far-root choice is divisible by at most two of the four primes; use it and retain the at least two coprime far primes. The near root is odd and nonexceptional, as is the far root in either parity, by the lemma. In the right core restore signs after choosing labels and taking the jumps in the reflected coordinates. This selection is independent for the two cores: the prime ranges and parity requirements are uniform over all reserved lengths, and changes of length allowed in the exceptional outer case do not invalidate the boundary conditions.

Partition the first arc block of length $t_1$ into consecutive blocks $P_1,Q_1$ of lengths $\lfloor t_1/2\rfloor,\lceil t_1/2\rceil$. Similarly partition the second into $P_2,Q_2$. Each of these four blocks has length at least $J$. They are in the order
\[
 \text{left core},\quad P_1,\quad Q_1,\quad P_2,\quad Q_2,\quad\text{right core}.
\]
The left near root must jump to $P_1$, the left far root to $P_2$, the right near root to $Q_2$, and the right far root to $Q_1$, as shown in Figure~\ref{fig:simultaneous-arc-blocks}. From each near root, all jumps towards the adjoining block of magnitude in $[B,kB]$ land centrally: the core has at most $A$ labels, and the block length is at least $J\ge kB+2k$. Use Lemma~\ref{lem:short-power-jumps} to select a coprime odd prime-power jump, avoiding the exceptional neighbor in the direction required by Lemma~\ref{lem:directed-central-path}.

For the left far jump into $P_2$, the common central difference range contains
\[
 [D_1+B,D_1+J-W-2k].
\]
Indeed the preceding core and first arc block have total size at most $A+D_1-1$, so the lower bound guarantees the margin $2k$. At the upper end, the difference from the rightmost core label to the last label of $P_2$ is $t_1+|P_2|\ge D_1-W+J$, which gives the other margin. The same reflected argument gives the range with $D_2$ for the right far jump into $Q_1$. At least two selected primes for each far jump are coprime to the root; their distinct landing labels have distinct neighbors in the required direction, so one avoids the exceptional neighbor.

Apply the directed-path lemma inside each block, to terminate at the inner endpoint of its own arc pair. For $P_1,Q_1,P_2,Q_2$ the far endpoints are respectively $b,g-1,g,c$, all nonexceptional and with matching root parities by the choices above: an even far endpoint has an odd root and thus an even landing label. Therefore all four directed paths exist. The endpoints of $P_1,Q_1$ to be joined are consecutive, as are those of $P_2,Q_2$. Join these pairs and reverse the second half of each path as needed to obtain the two long arcs. Together with their reserved stubs, the arc lengths are exactly $D_1,D_2$. The whole graph has the required coprime labeling by the full interval, proving sufficiency.
\end{proof}

\subsection{Explicit and asymptotic ranges}

\begin{corollary}[Comparable arcs: explicit bounds]\label{cor:comparable-arcs-explicit}
Write $P=r+s+1$, $q=\max(r,s)$ and $h,R$ as in Theorem~\ref{thm:simultaneous-cycle-arcs}. If $R\le10h$, the theorem applies whenever
\[
 h\ge10^5P\log(2P).
\]
For $P\le100$ the smaller bound $h\ge80(q+66)$ suffices; for $P\le300$ the bound $h\ge96(q+78)$ suffices.
\end{corollary}
\begin{proof}
First suppose $k\ge12$ is even, $Q_k>k(N-1)$ and
\[
 h\ge\max\{3300,4kB\}.
\]
Then $B\le h/48$ and $J\ge h/2-k-6$. As $q\ge1$, $B=q+3k+6\ge3k+7$, so $J-2k\ge h/2-3k-6\ge kB$. Moreover $5k+17\le h/24$ follows from $h\ge4k(3k+7)$, for $k\ge12$. Hence the far range for $D_i$ contains the interval
\[
 [D_i+B,D_i+11h/24].
\]
Its lower endpoint is at least $3300$ and at most $D_i+h/48$. Four successive applications of Lemma~\ref{lem:explicit-small-relative-prime} give four distinct primes in that range, since
\[
 \left(\frac{126}{125}\right)^4(D_i+h/48)
 <D_i+11h/24\qquad(D_i\le10h).
\]
The last inequality follows by substituting $D_i=10h$ in the difference, which is increasing in $D_i$. This verifies~\eqref{eq:simultaneous-arc-conditions}.

For the first displayed bound take $k$ from Lemma~\ref{lem:strong-primorial-k}. For $h\ge h_0=10^5P\log(2P)$, $N\le12h$, so $k\le K(h)=\max\{100,2\log(24h)+2\}$. Put $L=\log(2P)\ge\log6$. At $h_0$ we have $\log(24h_0)<15+2L$, giving $K(h_0)\le56L$. Also $L/P<0.6$ implies $P+3K(h_0)+6<104P$. Therefore
\[
 4K(h_0)(P+3K(h_0)+6)<23296 PL<h_0.
\]
The ratios $K(h)^j/h$, $j=1,2$, are decreasing as in the proof of Corollary~\ref{cor:arc-cutoff}, so the inequality $h\ge4kB$ holds for all larger $h$ as well.

For the practical bounds let $H_j=4j(q+3j+6)$ for even $j$. For $P\le300$, $q\le300$, direct multiplication for $j=24,26,28,30$ gives
\[
 Q_j>j(11H_{j+2}+P);
\]
at $q=P=300$ the respective right sides are $10550304,12500280,14644560,16989480$, all less than the respective primorials. For $j\ge32$, use $Q_j>j^5$ from the proof of Corollary~\ref{cor:arc-elementary-cutoff}. Since
\[
 q+3j+12\le\frac{408}{1024}j^2<\frac25j^2,\qquad
 H_{j+2}<\frac{17}{10}j^3,
\]
we have $11H_{j+2}+P<j^4$ for $j\ge32$. Thus the same inequality holds for every even $j\ge24$. Choose the largest even $j\ge24$ with $H_j\le h$, possible when $h\ge H_{24}$. Then $h<H_{j+2}$ and $N-1\le11h+P-2$, so $Q_j>j(N-1)$ and the preceding argument applies. For $P\le100$ the same reasoning starts at $j=20$: the additional right sides at $q=P=100$ are $3331920$ and $4137496$ for $j=20,22$, both below $Q_{20}=Q_{22}=4849845$. All finite inequalities are checked in \texttt{verify\_simultaneous\_arcs.py}. In both practical regimes $H_j\ge3300$. This proves the bounds.
\end{proof}

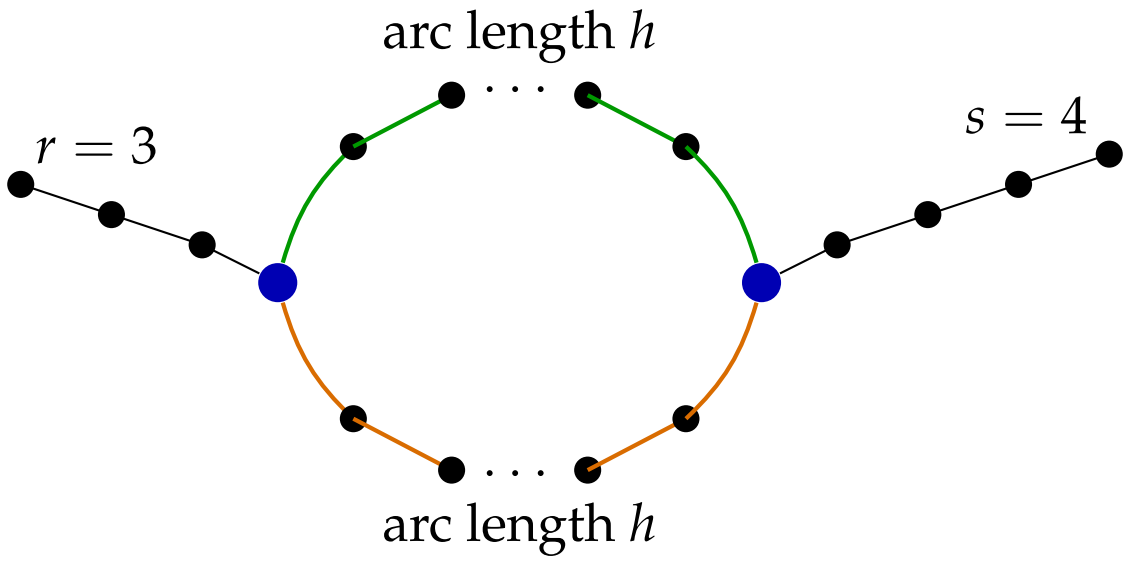
\begin{figure}[htbp]
\centering
\begin{tikzpicture}[font=\small,dot/.style={circle,fill=black,inner sep=1.8pt},root/.style={circle,fill=blue!70!black,inner sep=2.6pt}]
\node[root] (u) at (-1.6,0) {};\node[root] (v) at (1.6,0) {};
\draw[green!60!black,thick] (u) to[bend left=15] (-1.1,.9);
\node[dot] at (-1.1,.9) {};
\draw[green!60!black,thick] (-1.1,.9)--(-.45,1.24);
\node[dot] at (-.45,1.24) {};\node at (0,1.27) {$\cdots$};\node[dot] at (.45,1.24) {};
\draw[green!60!black,thick] (.45,1.24)--(1.1,.9);
\node[dot] at (1.1,.9) {};
\draw[green!60!black,thick] (1.1,.9) to[bend left=15] (v);
\draw[orange!85!black,thick] (u) to[bend right=15] (-1.1,-.9);
\node[dot] at (-1.1,-.9) {};
\draw[orange!85!black,thick] (-1.1,-.9)--(-.45,-1.24);
\node[dot] at (-.45,-1.24) {};\node at (0,-1.27) {$\cdots$};\node[dot] at (.45,-1.24) {};
\draw[orange!85!black,thick] (.45,-1.24)--(1.1,-.9);
\node[dot] at (1.1,-.9) {};
\draw[orange!85!black,thick] (1.1,-.9) to[bend right=15] (v);
\draw (u)--(-2.1,.25)--(-2.7,.45)--(-3.3,.65);
\foreach \x/\y in {-2.1/.25,-2.7/.45,-3.3/.65}{\node[dot] at (\x,\y) {};}
\draw (v)--(2.1,.25)--(2.7,.45)--(3.3,.65)--(3.9,.85);
\foreach \x/\y in {2.1/.25,2.7/.45,3.3/.65,3.9/.85}{\node[dot] at (\x,\y) {};}
\node[above] at (-2.8,.65) {$r=3$};\node[above] at (3.35,.85) {$s=4$};
\node at (0,1.63) {arc length $h$};
\node at (0,-1.63) {arc length $h$};
\end{tikzpicture}
\caption[Two equal long arcs with arbitrary large cycle length]{The graph $A_{2h,h;3,4}$ has both cycle arcs of length $h$. Corollary~\ref{cor:comparable-arcs-explicit} proves it uniformly prime for every $h\ge5600$; the two arcs are constructed simultaneously.}
\label{fig:balanced-long-cycle-example}
\end{figure}

\begin{corollary}[Independent arc lengths: a short-interval criterion]\label{cor:simultaneous-arcs-asymptotic}
There is an absolute constant $C_1$ such that the independence criterion classifies $A_{m,d;r,s}$ whenever $m$ is sufficiently large and
\[
 h\ge C_1\left((P+\log(2m))\log(2m)+R^{0.525}\right),
 \qquad P=r+s+1.
\]
\end{corollary}
\begin{proof}
The hypothesis implies $P\le m$, and hence $N\le2m$, for sufficiently large $m$ and $C_1\ge1$. Choose $k$ from Lemma~\ref{lem:strong-primorial-k}; then $k=O(\log(2m))$. As $B=q+3k+6$, increasing $C_1$ guarantees $h\ge\max(3300,4kB)$, so the near condition holds. The far ranges have length at least $11h/24-B\ge7h/16$ by the estimates in Corollary~\ref{cor:comparable-arcs-explicit}; their endpoints are $O(R)$, and their lower endpoints tend to infinity with $m$ since $h\ge C_1R^{0.525}$. The short-interval prime theorem of Baker, Harman and Pintz~\cite{BakerHarmanPintz2001} supplies a prime in $[x-x^{0.525},x]$ for sufficiently large $x$. Four disjoint subintervals of each far range, each of length a sufficiently large constant times $R^{0.525}$, supply four distinct primes when $C_1$ is sufficiently large. Thus~\eqref{eq:simultaneous-arc-conditions} holds without any bound on the arc ratio.
\end{proof}

\begin{theorem}[Large cycles independently of attachment distance]\label{thm:large-cycle-all-distances}
There exists an absolute constant $C_2$ such that for every $r,s\ge1$, if
\[
 \boxed{\quad m\ge C_2(r+s+1)\bigl(\log(2(r+s+1))\bigr)^3,\quad}
\]
then for every $1\le d\le m/2$,
\[
 A_{m,d;r,s}\text{ is uniformly prime}
 \quad\Longleftrightarrow\quad
 \alpha(A_{m,d;r,s})\ge\left\lceil\frac{m+r+s}{2}\right\rceil.
\]
In particular, for each pair of fixed arm lengths every sufficiently large cycle is classified, uniformly over its attachment distances, not merely at fixed $d$.
\end{theorem}
\begin{proof}
Put $P=r+s+1$, $L=\log(2m)$ and $K=10^6$. If $d+P\le m/(KL^2)$, the longer arc has $t=m-d-1\ge m/3$ for $m\ge6$, and
\[
 3\cdot10^5(d+P)\log^2(2(d+P))\le 0.3m<t.
\]
The single-arc theorem (Theorem~\ref{thm:long-cycle-arc}) gives the result.

Otherwise choose $C_2$ sufficiently large so that $P L^3/m\le1/(8KC_1)$ and $m$ is sufficiently large for Corollary~\ref{cor:simultaneous-arcs-asymptotic}, where $C_1\ge1$ is its constant. This uniform choice is possible: at $m_0=C_2P(\log(2P))^3$, the ratio $P(\log(2m_0))^3/m_0$ is $O((1+\log C_2)^3/C_2)$ uniformly for $P\ge3$, and the ratio decreases for $m\ge m_0$ sufficiently large. In particular $P\le m/(2KL^2)$, so $d>m/(2KL^2)$. Moreover
\[
 C_1 P L\le m/(8KL^2),\qquad
 C_1 L^2\le m/(8KL^2),\qquad
 C_1 m^{0.525}\le m/(8KL^2)
\]
by increasing $C_2$ again, since the latter two ratios tend to zero as $m\to\infty$. Their sum is less than $d$. As $R\le m$, Corollary~\ref{cor:simultaneous-arcs-asymptotic} now applies. Both regimes give necessity and sufficiency.
\end{proof}

Theorem~\ref{thm:large-cycle-all-distances} removes the attachment-distance parameter entirely from the large-cycle regime for distinct cycle roots. In particular, it establishes the independence criterion eventually along every family with $r+s=o(m/\log^3 m)$. This is stronger than the earlier fixed-short-arc reduction and includes two equal long arcs. The case where all four distinct-root structural paths grow comparably is treated in the next section.

\section{Four simultaneous paths with absolute length bounds}\label{nav:sec:four-paths}
The construction of Section~\ref{nav:sec:simultaneous-arcs} uses the whole pendant arms as parts of the two cores. Thus its numerical hypothesis still depends on the size of those arms. We now reserve only short segments of the arms. The resulting path cores have bounded order, independently of all four structural lengths. The difficulty is to control three attachment labels in each core, and to assign the two long arm blocks to the two ends of the numerical interval in an appropriate order.

\subsection{Flexible internal labels in a consecutive core}

\begin{lemma}[Five accessible labels at a path interior]\label{lem:five-root-access}
Label a path consecutively in either direction. If a specified vertex has at least seven vertices on either side, its label $x$ can be replaced by at least five distinct labels of its original parity, all in $[x-6,x+6]$, by reversing a seven-label segment containing it. The labels at the path endpoints are unchanged.
\end{lemma}
\begin{proof}
In numerical increasing order consider the seven-label intervals beginning at $x-j$ for $0\le j\le6$. Reversing one preserves consecutive differences inside it. The two boundary edges, where present, have difference seven, and are coprime provided $x-j\not\equiv0,1\pmod7$. Exactly five choices satisfy this condition. The new label at the specified vertex is $x+6-2j$, proving the assertion. The distance hypothesis keeps the reversed segment away from both endpoints.
\end{proof}

\subsection{The finite parity selection}

Let the two cycle arcs of $A_{m,d;r,s}$ have lengths $D_1=d$, $D_2=m-d$. Reserve $u,v$ vertices of the two arms, measured from the respective cycle roots outwards, and $e,f$ vertices of one arc at each root. All four reserved lengths will lie in $[8,15]$. The left core is a path from the reserved arm tip through the first cycle root to its arc stub tip, of order $n_L=u+e+1$; the right core has order $n_R=v+f+1$. The two remaining pendant blocks have lengths $l=r-u$ and $t=s-v$. They occupy the extreme ends of the label interval, in either order. Between them, place the two path cores and the two paired arc blocks as follows:
\[
 \text{outer arm},\quad H_L,\quad P_1,Q_1,\quad P_2,Q_2,\quad
 H_R,\quad\text{outer arm}.
\]
The $P_i,Q_i$ pair will contain the internal vertices of the remaining part of arc $i$; their two inner numerical endpoints will be joined consecutively. The left core has specified arm tip $L_0$, original root $L_1$, and arc stub tip $L_2$; the right core has $R_0,R_1,R_2$ in the corresponding order. The endpoints of the cores means $L_0,L_2$ and $R_0,R_2$, not the outer ends of the full interval.

\begin{lemma}[Parity choices for the eight blocks]\label{lem:four-path-parities}
Suppose $m$ is even or at least one of $r,s$ is odd. On every full interval $[a,C]$, $C=a+m+r+s-1$, make the following choices:
\begin{itemize}
\item the parities of the four reserves $u,v,e,f$;
\item the directions $L,R\in\{0,1\}$ of consecutive labelings of the two core paths, with $0$ increasing and $1$ decreasing in their respective signed coordinates (the right core uses negated labels);
\item $\lambda=1$ if the left arc stub is on arc 2 (otherwise it is on arc 1), and $\rho=1$ if the right arc stub is on arc 1 (otherwise on arc 2);
\item $\sigma=0$ for the natural order of the extreme arm blocks, or $\sigma=1$ to exchange them.
\end{itemize}
These choices can be made with $\lambda+\rho>0$, so that all of the following parity requirements hold. Let $b,c$ be the first and last numerical label of the interval between the cores, and $g$ the first label in the second arc pair. For $P_1,Q_1,P_2,Q_2$, their respective attaching core labels must be odd if $b,g-1,g,c$ are even. In each pendant block the attaching arm-tip label must be odd if its length is odd and its outer endpoint even. In addition, one may designate either full outer endpoint as exceptional; if the corresponding arm block has even length and that endpoint is odd, require its attaching arm-tip label to be odd. No further parity requirements are imposed.
\end{lemma}
\begin{proof}
All choices and requirements depend only on the five input parities $(m,D_1,r,s,a)\bmod2$ and the designation $Z$ of an exceptional endpoint (none, left, or right). To give an explicit certificate for every case, write $A=a+(l\text{ if }\sigma=0,\ t\text{ if }\sigma=1)$ for the left signed core start and $B=-C+(t\text{ if }\sigma=0,\ l\text{ if }\sigma=1)$ for the right signed core start. In the formulas in this proof work modulo two. The three labels in the left core, from arm tip to arc stub tip, have parities
\[
 (A,A+u,A+n_L-1)\quad (L=0),
 \qquad(A+n_L-1,A+e,A)\quad(L=1);
\]
use $(B,v,f,n_R,R)$ in the corresponding formula for the right core. Negating the right labels does not change parity. The left arc-1 and arc-2 roots are $(L_1,L_2)$ if $\lambda=1$, otherwise $(L_2,L_1)$; the right arc-2 and arc-1 roots are $(R_1,R_2)$ if $\rho=1$, otherwise $(R_2,R_1)$. The boundary parities are
\[
 b=A+n_L,\qquad c=B+n_R,\qquad
 g=b+D_1-1-(1-\lambda)e-\rho f .
\]
For the two arm tips, the corresponding outer endpoints are $(a,C)$ when $\sigma=0$ and $(C,a)$ when $\sigma=1$. These formulas give the parity requirements explicitly.

Table~\ref{tab:four-path-parity} lists choices satisfying the requirements for each input. Each entry gives the nine bits $uvef\,LR\,\lambda\rho\sigma$ in that order, with spaces inserted between the three groups. Substitution in the preceding formulas verifies all entries; the exact table check is also included in \texttt{verify\_four\_paths.py}. This covers all admissible input parities and proves the lemma.
\end{proof}

\begin{table}[htbp]
\centering
\small
\setlength{\tabcolsep}{11pt}
\begin{tabular}{c|ccc}
\toprule
$(m,D_1,r,s,a)$ & No outer exception & Left exception & Right exception\\
\midrule
00000 & 0001 01 010 & 0001 01 010 & 0010 10 100\\
00001 & 0001 01 010 & 0001 01 010 & 0001 01 010\\
00010 & 0001 01 011 & 0001 01 011 & 0001 01 011\\
00011 & 0001 01 010 & 0001 01 010 & 0001 01 010\\
00100 & 0001 01 010 & 0001 01 010 & 0001 01 010\\
00101 & 0001 01 010 & 0001 01 010 & 0001 01 011\\
00110 & 0001 01 010 & 0001 01 010 & 0001 01 010\\
00111 & 0010 10 100 & 0010 10 100 & 0010 10 100\\
01000 & 0000 00 010 & 0000 00 010 & 0000 00 010\\
01001 & 0000 00 010 & 0000 00 010 & 0000 00 010\\
01010 & 0000 00 010 & 0000 00 010 & 0000 00 010\\
01011 & 0000 00 010 & 0000 00 010 & 0000 00 010\\
01100 & 0000 00 010 & 0000 00 010 & 0000 00 010\\
01101 & 0000 00 010 & 0000 00 010 & 0000 00 010\\
01110 & 0000 00 010 & 0000 00 010 & 0000 00 010\\
01111 & 0000 00 010 & 0000 00 010 & 0000 00 010\\
10010 & 0000 00 011 & 0000 00 011 & 0000 00 011\\
10011 & 0000 00 010 & 0000 00 010 & 0000 00 010\\
10100 & 0000 00 010 & 0000 00 010 & 0000 00 010\\
10101 & 0000 00 011 & 0000 00 011 & 0000 00 011\\
10110 & 0000 00 010 & 0000 00 010 & 0000 00 010\\
10111 & 0100 00 011 & 0110 11 100 & 0100 00 011\\
11010 & 0000 00 011 & 0000 00 011 & 0000 00 011\\
11011 & 0000 00 010 & 0000 00 010 & 0000 00 010\\
11100 & 0000 00 010 & 0000 00 010 & 0000 00 010\\
11101 & 0000 00 011 & 0000 00 011 & 0000 00 011\\
11110 & 0000 00 010 & 0000 00 010 & 0000 00 010\\
11111 & 0100 00 011 & 0100 01 010 & 0100 00 011\\
\bottomrule
\end{tabular}
\caption{Parity certificate for the four-path construction. The input and output strings consist of parity bits; the output groups encode $uvef$, $LR$, and $\lambda\rho\sigma$.}
\label{tab:four-path-parity}
\end{table}

\subsection{Prime windows for all six attachments}

\begin{lemma}[A smaller relative prime interval]\label{lem:four-path-prime-gap}
For every real $x\ge50000$, there is a prime in $(x,1001x/1000]$.
\end{lemma}
\begin{proof}
For $x\ge4\cdot10^6$, use Proposition 6.8 of Dusart~\cite{Dusart2010}, as in Lemma~\ref{lem:explicit-small-relative-prime}: the factor $1+1/(25\log^2 x)$ is less than $1001/1000$ there. For the finite interval, a sieve of Eratosthenes up to $4020000$ verifies that $49999$ is prime, that a next prime beyond $4000000$ is in the sieve, and that every consecutive prime pair $p,q$ with $49999\le p\le4000000$ satisfies $1000q\le1001p$. The verifier \texttt{verify\_four\_paths.py} performs this check. For $50000\le x<4000000$, apply the inequality to the largest prime at most $x$ and its successor.
\end{proof}

\begin{lemma}[Common jump windows for four long paths]\label{lem:four-path-jump-windows}
Let $h=\min(r,s,D_1,D_2)>31$ and $T=\max(r,s,D_1,D_2)$, and $N=r+s+D_1+D_2$. Take $k$ as in Lemma~\ref{lem:strong-primorial-k}. Fix directions, stub assignments and the extreme-arm order as in Lemma~\ref{lem:four-path-parities}, and let each of $u,v,e,f$ vary in $[8,15]$ with its fixed parity. Split each remaining arc block into halves of lengths differing by at most one, with the smaller half first. For each of the six connections (four arc-block attachments and two arm-block attachments), take the integer difference interval common to all these reserve choices and to every possible root label in its core, with landing labels at distance at least $2k$ from the two block ends. Its length (upper minus lower endpoint), after raising its lower endpoint to at least $3300$, is at least
\[
 h/2-3795-4k.
\]
Moreover every possible root label for any fixed connection varies over an interval of diameter less than $3300$.
\end{lemma}
\begin{proof}
Each core has order at most $31$. Each remaining pendant block has length at least $h-15$; each arc pair has total length at least $h-31$, so each half has length at least $h/2-16$. Each of the eight label block lengths varies by at most $14$ as the four reserves vary, so each block boundary varies by at most $112$.

In a fixed layout, for a core interval $[l_0,l_1]$ and target interval $[b,c]$ to its right, the common central jump window is
\[
 [b-l_0+2k,c-l_1-2k],
\]
and to its left it is $[l_1-c+2k,l_0-b-2k]$. These intervals have length $|[b,c]|-|[l_0,l_1]|-4k\ge h/2-47-4k$. Each of their two endpoints varies by at most $224$ over all reserve choices. Intersecting the windows loses at most $448$ in length compared with any fixed one of them. Their lower endpoint is positive whenever the blocks are disjoint, so raising it to at least $3300$ loses at most another $3300$. This proves the bound when $h>31$ and all the blocks are present, as in the applications below. The range of possible labels in a core has diameter at most $112+30<3300$.
\end{proof}

\subsection{The simultaneous construction}

\begin{theorem}[All four comparable paths]\label{thm:four-comparable-paths}
For $A_{m,d;r,s}$ put
\[
 h=\min(r,s,d,m-d),\qquad T=\max(r,s,d,m-d).
\]
If
\[
 \boxed{\quad h\ge30000,\qquad T\le10h,\quad}
\]
then
\[
 \boxed{\quad G\text{ is uniformly prime}\quad\Longleftrightarrow\quad
 \alpha(G)\ge\lceil |V(G)|/2\rceil.\quad}
\]
The threshold is absolute: none of the four lengths needs to be large in comparison with the others.
\end{theorem}
\begin{proof}
Necessity is Theorem~\ref{uni:thm:alpha}. Assume admissibility from Proposition~\ref{prop:two-leaf-alpha}. Put $N=m+r+s\le40h$ and use $k$ from Lemma~\ref{lem:strong-primorial-k}; thus $Q_k>k(N-1)$. Let $z$ be the unique multiple of $Q_k$ in the full interval $[a,C]$, if any.

Choose the layout by Lemma~\ref{lem:four-path-parities}, designating an exceptional end only if $z=a$ or $z=C$. Its four reserve lengths will have the chosen parities and take values in $[8,15]$, so each has four choices. For each connection, choose a fixed quartet of distinct odd primes in the common difference interval from Lemma~\ref{lem:four-path-jump-windows}. Such quartets exist. Indeed $k\le K(h)=\max\{100,2\log(80h)+2\}$ and at $h=30000$ we have $3795+4K(h)=4195<h/6$; as in Corollary~\ref{cor:arc-cutoff}, $K(h)/h$ is decreasing thereafter. The common window has length at least $h/3$, with lower endpoint $x\ge3300$ and upper endpoint at most $N-1$. If $x<50000$, four applications of Lemma~\ref{lem:explicit-small-relative-prime} stay within $x(126/125)^4<x+1620<x+h/3$. If $x\ge50000$, four applications of Lemma~\ref{lem:four-path-prime-gap} stay within
\[
 x(1001/1000)^4 < x+h/3,
\]
because $x\le40h$ and $40((1001/1000)^4-1)<1/3$. All these primes exceed $3300$.

For a given connection call a prospective root label weak if divisible by at least three of its four primes. By the last assertion of Lemma~\ref{lem:four-path-jump-windows}, two different labels in its possible core range cannot be divisible by the same selected prime. Thus at most one prospective label in that range is weak. A nonweak label has at least two coprime prime choices. We now select the reserves and labels so that all six roots are nonweak and nonexceptional, and all the needed numerical boundaries are nonexceptional. This will not change any of the parities.

First choose $u,v$. The starting labels $A,B$ of the two signed cores each depend on exactly one of $u,v$ with coefficient $-1$, and on different variables (depending on the order of the outer arm blocks). Each starting label is the label of one core tip in the chosen consecutive direction, with its own quartet. Avoid its weak value, and avoid $z$ at that signed start or its preceding label (in the right signed coordinates avoid $-z$). The latter pair has opposite parities, so together it excludes at most one of the four same-parity choices. Hence at most two choices are excluded per reserve. The preceding labels of the two cores are the inner endpoints of the two outer arm blocks.

Now choose $e,f$. The last signed core labels $A+u+e$ and $B+v+f$ each vary with its own arc reserve. Each labels the other core tip. Avoid its weak label and the exceptional label at that tip or its succeeding label, again at most two excluded choices. The succeeding labels are $b$ and $-c$ in signed coordinates. Since $\lambda+\rho>0$, the middle arc boundary $g=A+u+D_1+\lambda e-\rho f$ can be changed by two by varying one of the arc reserves by two. Select that reserve last. Avoiding $z$ at $g$ or $g-1$ excludes at most one further choice, so four choices suffice. The two core endpoints and their adjacent labels, and all four arc far endpoints $b,g-1,g,c$, are now nonexceptional. The full outer labels $a,C$ need not be nonexceptional; they lie on the pendant blocks.

Label both cores consecutively in the selected directions. Their two endpoint labels are already nonweak. Each original cycle root is interior to its core, at distances $u,e$ (or $v,f$) from the tips. Use Lemma~\ref{lem:five-root-access} to choose its label among five labels of the same parity, keeping the tips fixed. At most one of the labels is weak for its connection and at most one equals the exceptional label. Thus an allowable choice exists in each core. All six core attachments now have their required parity, and all are nonweak and nonexceptional.

For each cycle-arc block choose a prime jump coprime to its root, using its quartet. At least two such primes exist, and either sign of jump is prescribed by the relative positions of its core and the block. The landing labels are central, by the common windows. Choose one whose neighboring label in the direction required by Lemma~\ref{lem:directed-central-path} avoids $z$; at most one of the two candidates is excluded. (Use $-z$ in reflected coordinates.) The lemma constructs a path through each arc block terminating at the inner endpoint of its pair. Its far endpoint is nonexceptional; if even, its attaching root is odd by the parity table, so the landing label is even. Join the two consecutive endpoints in each pair, reversing one path, to form the two arcs together with their reserved stubs.

Finally attach the two remaining pendant paths, in the selected order of outer label blocks. From its attaching arm tip use one of the coprime primes in its quartet, jumping to a central label $y$ of the corresponding block. If $y$ is even, Theorem~\ref{thm:central-even-path} provides the entire pendant path. If $y$ is odd, its root label was even. The parity choices then exclude an odd-length even-start block (orient it from the full outer end), and exclude an even-length block with an exceptional odd outer endpoint. For an odd-length odd-start block there is a Hamiltonian cycle. For an even-length block whose endpoints are nonexceptional, there is also a Hamiltonian cycle since its length exceeds $k$; open the cycle at $y$. If instead its unique exceptional endpoint is even, use the final assertion of Theorem~\ref{thm:central-even-path}. These cases exhaust the possibilities because the inner endpoint of each pendant block was chosen nonexceptional. Thus each arm attaches with its full remaining length. All blocks and cores use disjoint labels partitioning the full interval, and all prescribed edges are coprime. The reserved lengths and the remaining lengths add to the four original structural lengths, completing the proof.
\end{proof}

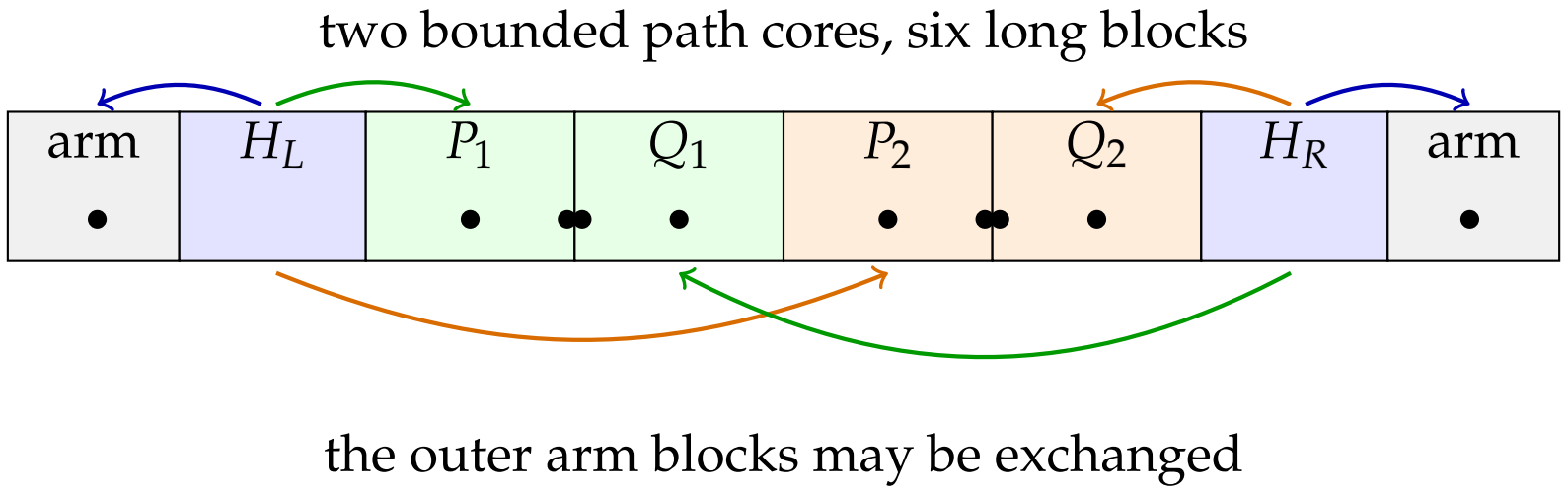
\begin{figure}[htbp]
\centering
\begin{tikzpicture}[font=\small]
\draw[fill=gray!12] (0,0) rectangle (1.15,1);
\draw[fill=blue!11] (1.15,0) rectangle (2.4,1);
\draw[fill=green!10] (2.4,0) rectangle (3.8,1);
\draw[fill=green!10] (3.8,0) rectangle (5.2,1);
\draw[fill=orange!14] (5.2,0) rectangle (6.6,1);
\draw[fill=orange!14] (6.6,0) rectangle (8,1);
\draw[fill=blue!11] (8,0) rectangle (9.25,1);
\draw[fill=gray!12] (9.25,0) rectangle (10.4,1);
\foreach \x/\t in {.575/{arm},1.775/{$H_L$},3.1/{$P_1$},4.5/{$Q_1$},5.9/{$P_2$},7.3/{$Q_2$},8.625/{$H_R$},9.825/{arm}}{\node at (\x,.78) {\t};}
\foreach \x in {.6,3.1,4.5,5.9,7.3,9.8}{\fill (\x,.28) circle (1.8pt);}
\fill (3.75,.28) circle (1.8pt);\fill (3.85,.28) circle (1.8pt);\draw[very thick] (3.75,.28)--(3.85,.28);
\fill (6.55,.28) circle (1.8pt);\fill (6.65,.28) circle (1.8pt);\draw[very thick] (6.55,.28)--(6.65,.28);
\draw[->,blue!70!black,thick] (1.7,1.05) to[bend right=24] (.6,1.05);
\draw[->,blue!70!black,thick] (8.7,1.05) to[bend left=24] (9.8,1.05);
\draw[->,green!60!black,thick] (1.8,1.05) to[bend left=23] (3.1,1.05);
\draw[->,orange!85!black,thick] (8.6,1.05) to[bend right=23] (7.3,1.05);
\draw[->,orange!85!black,thick] (1.8,-.08) to[bend right=22] (5.9,-.08);
\draw[->,green!60!black,thick] (8.6,-.08) to[bend left=28] (4.5,-.08);
\node[above] at (5.2,1.2) {two bounded path cores, six long blocks};
\node[below] at (5.2,-1.02) {the outer arm blocks may be exchanged};
\end{tikzpicture}
\caption[Eight label blocks for four simultaneous paths]{The two gray blocks supply the pendant arms; the two pairs of colored blocks supply the cycle arcs. The blue path cores contain only bounded reserves from the four structural paths. Each pair of arc blocks joins at consecutive inner endpoints, and the two gray blocks may exchange which arm tip they meet.}
\label{fig:four-path-eight-blocks}
\end{figure}

\begin{corollary}[An asymptotic criterion without a bounded ratio]\label{cor:four-paths-short-interval}
There is an absolute constant $C_3$ such that for sufficiently large $T$, the independence criterion classifies $A_{m,d;r,s}$ whenever $h\ge C_3 T^{0.525}$, without a restriction on $T/h$.
\end{corollary}
\begin{proof}
We have $N\le4T$ and $k=O(\log(2T))$, so Lemma~\ref{lem:four-path-jump-windows} gives common windows of length at least $h/3$ for all sufficiently large $T$ in this regime. Their endpoints are $O(T)$. Four disjoint subintervals of each window, of length a sufficiently large constant times $T^{0.525}$, each contain a prime by the theorem of Baker, Harman and Pintz~\cite{BakerHarmanPintz2001} (use subintervals beyond the fixed lower threshold if needed). Increasing $C_3$ makes this possible and gives the same quartets of primes exceeding $3300$. The rest of the proof of Theorem~\ref{thm:four-comparable-paths} is unchanged.
\end{proof}

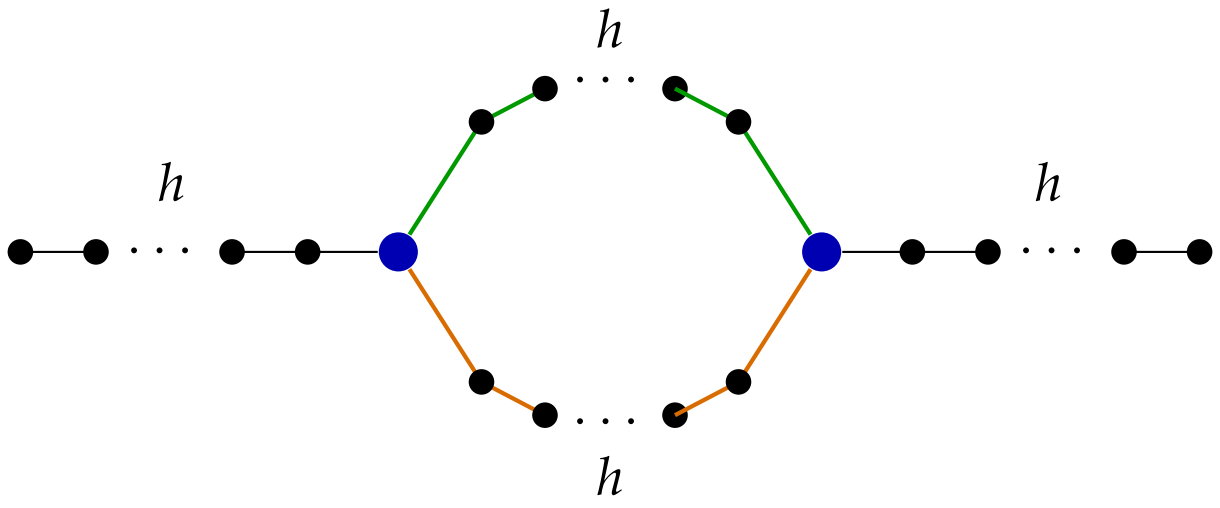
\begin{figure}[htbp]
\centering
\begin{tikzpicture}[font=\small,dot/.style={circle,fill=black,inner sep=1.7pt},root/.style={circle,fill=blue!70!black,inner sep=2.6pt}]
\node[root] (u) at (-1.4,0) {};\node[root] (v) at (1.4,0) {};
\draw[green!60!black,thick] (u)--(-.85,.86)--(-.43,1.08);\node[dot] at (-.85,.86) {};\node[dot] at (-.43,1.08) {};
\node at (0,1.13) {$\cdots$};\node[dot] at (.43,1.08) {};
\draw[green!60!black,thick] (.43,1.08)--(.85,.86)--(v);\node[dot] at (.85,.86) {};
\draw[orange!85!black,thick] (u)--(-.85,-.86)--(-.43,-1.08);\node[dot] at (-.85,-.86) {};\node[dot] at (-.43,-1.08) {};
\node at (0,-1.13) {$\cdots$};\node[dot] at (.43,-1.08) {};
\draw[orange!85!black,thick] (.43,-1.08)--(.85,-.86)--(v);\node[dot] at (.85,-.86) {};
\draw (u)--(-2,0)--(-2.5,0);\node[dot] at (-2,0) {};\node[dot] at (-2.5,0) {};
\node at (-2.95,0) {$\cdots$};\draw (-3.4,0)--(-3.9,0);\node[dot] at (-3.4,0) {};\node[dot] at (-3.9,0) {};
\draw (v)--(2,0)--(2.5,0);\node[dot] at (2,0) {};\node[dot] at (2.5,0) {};
\node at (2.95,0) {$\cdots$};\draw (3.4,0)--(3.9,0);\node[dot] at (3.4,0) {};\node[dot] at (3.9,0) {};
\node at (0,1.48) {$h$};\node at (0,-1.48) {$h$};
\node[above] at (-2.9,.2) {$h$};\node[above] at (2.9,.2) {$h$};
\end{tikzpicture}
\caption[A cycle and two arms of comparable lengths]{Every graph $A_{2h,h;h,h}$ is uniformly prime for $h\ge30000$ by Theorem~\ref{thm:four-comparable-paths}. All four paths have the same length, so the large-arm and large-cycle dominance hypotheses alone would not settle this whole family.}
\label{fig:four-equal-paths}
\end{figure}

Corollary~\ref{cor:four-paths-short-interval} implies that any counterexample of distinct-root type with unbounded order must have at least one of its four structural lengths smaller than $C_3 T^{0.525}$ for all sufficiently large $T$. The result removes the regime in which all four paths have comparable long lengths. It does not by itself give a global order bound: a counterexample could have some short structural paths while the others grow, and the corresponding fork parity analysis is carried out in the next section.

\section{A unified completion theorem for all two-leaf forms}\label{nav:sec:unified-completion}
The bounded path cores of Section~\ref{nav:sec:four-paths} have a further use. With an appropriate choice of the reserved incidences and the numerical block order, the same arithmetic completes off-cycle forks and common-root cycles. We give a single sufficient criterion covering all three structural forms. The new feature for a few odd-cycle fork parities is an odd exceptional label at the exterior tip of a core: there we use a dyadic jump instead of a prime jump.

\subsection{A layout-independent completion principle}

\begin{definition}[Structural paths, reserved cores and units]\label{def:structural-units}
In the following description, a \emph{structural path} is one of the two arms, one of the two cycle arcs for distinct roots, the entire cycle for a common root or off-cycle fork, or the stem of a fork when its length is positive. Regard a cycle based at one root as a path from that root to itself with its internal vertices distinct. For each branch or attachment vertex, reserve two of its incident structural-path ends, using a length between $8$ and $27$ at each reserved end. (The two ends of a based cycle count as different incidences.) These two reserves and their common vertex form one path core. A common-root cycle has one core, and the other forms have two. The original branching vertices are interior to the cores; each core tip has exactly one remaining attachment, and each interior branching vertex has one or two. The unreserved vertices of each pendant arm form one block, and those of each structural path connecting two core vertices form one pair of blocks, with the smaller half first. The two halves will be traversed so as to meet at their consecutive inner endpoints. We call each core, each pendant block, and each entire pair a \emph{unit}. There are at most six units, hence at most eight individual blocks of labels.
\end{definition}

Fix a numerical order of these units, the incidences reserved, the parities of the reserve lengths, the consecutive labeling directions of the cores, and the assignment of the two ends of each connecting path to its two halves. The actual reserve lengths can still vary over ten choices of their fixed parity in $[8,27]$. The length of each unit is affine in the reserves: a core has order one plus its two reserves, a pendant block has order its arm length minus the reserve at its root if any, and a pair has order its structural length minus one and minus the reserves at its two ends.

\begin{theorem}[Bounded path-core completion]\label{thm:unified-core-completion}
Let $G$ be a connected unicyclic graph with exactly two leaves, let $h,T$ denote the minimum and maximum of its structural lengths, and suppose $h\ge30000$, $T\le10h$. For every full interval $[a,C]$ of its order $N$, take $k$ as in Lemma~\ref{lem:strong-primorial-k}, and let $z$ denote its unique multiple of $Q_k$ if there is one. Suppose a layout of the preceding kind is available with the following properties.
\begin{enumerate}
\item Each proper unit-boundary position, as an affine function of the reserves, is nonconstant. No core is at a full outer endpoint, except in the special case described below. If $z$ equals a full outer endpoint, the outer unit there is a pendant block, except in that special case.
\item For the two halves of each connecting path, an even far endpoint (the extreme facing away from the consecutive joining edge) requires its attaching root label to be odd. For a pendant block, an odd length and even endpoints require an odd attaching root; an even length with an exceptional odd full outer endpoint also requires an odd attaching root. These requirements refer to the parities of the consecutive core labels.
\item In the permitted special case, $z$ is an odd full outer endpoint, the unit there is a path core with its outer tip labeled $z$, and the next unit towards the interior is a connecting-path pair, whose adjacent half attaches to that very tip. This half has an odd far endpoint. The exceptional tip is to use a dyadic jump rather than a prime jump.
\end{enumerate}
If these conditions can be met for every full interval, then $G$ is uniformly prime. The same assertion holds for sufficiently large $T$ under $h\ge C_4T^{0.525}$ for a sufficiently large absolute constant $C_4$, without a ratio restriction.
\end{theorem}
\begin{proof}
There are at most two cores, each of order at most $55$, and at most six other blocks. Every block containing unreserved vertices has length at least $h/2-28$: a paired path has at least $h-55$ internal vertices after reserves, and a pendant block has at least $h-27$. Each individual block length changes by at most $38$ as the reserves vary, even after halving a paired path. Hence every block boundary changes by at most $304=8\cdot38$, and every possible label of a given core lies in an interval of diameter at most $304+54<3300$.

For each ordinary root-to-block connection use the common difference window over all reserves of the selected parities and all labels of the corresponding core, requiring the landing label to be at least $2k$ from both block endpoints. As in Lemma~\ref{lem:four-path-jump-windows}, the window in a fixed layout has length at least $h/2-28-55-4k$. Its two endpoints change by at most $608$ each. After intersection and raising the lower bound to at least $3300$, the window has length at least
\[
 h/2-4599-4k.
\]
Here raising the lower bound loses at most $3300$, since the blocks and cores are disjoint and ordered. With $N\le4T\le40h$, we have $k\le K(h)=\max(100,2\log(80h)+2)$. At $h=30000$, $4599+4K(h)=4999<h/6$, and the ratios $1/h$ and $K(h)/h$ decrease thereafter. Thus the windows have length at least $h/3$. Their upper endpoints are at most $N-1$. Exactly as in Theorem~\ref{thm:four-comparable-paths}, four successive applications of Lemma~\ref{lem:explicit-small-relative-prime} if the lower endpoint is below $50000$, or of Lemma~\ref{lem:four-path-prime-gap} otherwise, supply four distinct primes exceeding $3300$ in each window. For the ratio-free condition, $k=O(\log(2T))$ and the windows have length at least $h/3$ and endpoints $O(T)$ when $T$ is sufficiently large. The short-interval prime theorem of Baker, Harman and Pintz~\cite{BakerHarmanPintz2001} on four disjoint subintervals supplies such quartets on increasing $C_4$. The following selection argument is the same in both regimes.

For each ordinary attachment, call a prospective root label weak if it is divisible by at least three of its four selected primes. There is at most one weak value for that attachment over the entire possible core range: two different such values would share a prime divisor exceeding their difference. The endpoints of each path core, in its specified consecutive direction, are the labels of its two tips, each associated with exactly one attachment. Each of these labels except the possible special outer tip is a nonconstant affine function of the reserves, by condition 1. Exclude its weak value, if any. Also exclude $z$ at either flanking label of each proper unit boundary. Those labels have opposite parities, so only one of the two equalities can hold for the selected reserve parities. Each excluded equality is a nonconstant affine equality in the reserve variables.

There are at most four tip constraints and at most five proper-boundary constraints. With ten choices independently for each of the $p$ reserves ($p=2$ or $4$), any one nonconstant affine equality rules out at most $10^{p-1}$ of the $10^p$ tuples: fix all variables except one with nonzero coefficient. At most nine equalities are excluded. Thus at least one tuple satisfies all conditions. This single counting argument replaces the successive boundary choices in the earlier construction. In particular, all ordinary tip labels are nonweak and nonexceptional, and the far endpoints of every connecting-path pair are nonexceptional. Indeed such endpoints flank unit boundaries, or are full outer endpoints, where by condition 1 the exceptional value does not occur on a pair. The inner endpoints of pendant blocks (or both endpoints for an interior pendant block) are nonexceptional.

Label the selected cores consecutively in their prescribed directions. At every interior branching label apply Lemma~\ref{lem:five-root-access}: at least five distinct labels of the same parity are available with the tips unchanged. At most two are weak (one for each possible attachment at this vertex), and at most one is $z$. Hence choose a label avoiding all three exclusions. This yields all root labels nonweak and nonexceptional except the permitted special tip.

For every ordinary connection choose a prime jump of its prescribed sign, coprime to the root. At least two primes in the quartet work. Their landings are central. For a paired block choose one of them whose neighbor in the required direction is not $z$; distinct primes have distinct neighboring labels. Odd root labels jump to even labels, so Lemma~\ref{lem:directed-central-path}, or its reflected version, applies with condition 2 to end the path at the inner endpoint of its half. In the special case with odd root label $z$, the magnitude interval for central jumps to its adjacent half contains
\[
 [n+2k,n+J-1-2k],
\]
where $n\le55$ is the core order and $J\ge h/2-28$ is the half length. For $h\ge30000$, $T\le10h$, we have $J\ge n+6k+1$ by the bound on $K(h)$ and its decreasing ratio to $h$; the same inequality holds for large $T$ in the ratio-free regime because $k=O(\log(2T))$. The interval therefore contains a power of two. Its jump from the exterior odd tip is coprime and lands at a central odd label. The half has an odd far endpoint by condition 3; neither it nor the required neighboring label of the landing is exceptional, because $z$ is in the core. The same directed lemma constructs the special half-path. Join the inner consecutive endpoints of each pair, restoring its entire structural path together with its reserved ends.

For each pendant block, if the root is odd then its prime jump lands even, and Theorem~\ref{thm:central-even-path} completes it. If the root is even, the landing is odd. Condition 2 excludes an odd-length even-start interval and an even-length interval with an exceptional odd outer endpoint. An odd-length odd-start block is Hamiltonian. An even-length block with neither endpoint exceptional is also Hamiltonian, since its length exceeds $k$. Open such a cycle at the landing. If the remaining possibility occurs, namely an even-length block with its unique exceptional value at an even endpoint, the final assertion of Theorem~\ref{thm:central-even-path} supplies the path from the central odd landing. Thus all pendant blocks are completed. The two core stubs at each vertex and the completed external paths give exactly $G$, and the disjoint label blocks partition the full interval. This proves the theorem.
\end{proof}

\subsection{Explicit layout certificates for the fork forms}

We now verify the hypotheses of the completion theorem without any numerical restrictions beyond its length hypotheses. The entries in the following tables are parity certificates, not searches depending on large interval starts. The input length parities and the parity of $a$ determine the parity of $C=a+N-1$. A designation $Z=0,L,R$ means no exceptional outer endpoint, an exceptional first endpoint, or an exceptional last endpoint, respectively; an interior exceptional value is covered by $Z=0$. All other arithmetic restrictions have already been separated in Theorem~\ref{thm:unified-core-completion}.

For a fork with positive stem, number its six incidences $c_0,c_1$ (the two cycle ends at the cycle root), $s_0,s_1$ (the two stem ends, at the cycle root and the branch), and $a_0,a_1$ (the two arm ends at the branch). The two cores are denoted $U,V$ for the cycle root and branch root. The six units, in numerical codes, are
\[
 0=U,\quad 1=V,\quad 2=\text{cycle pair},\quad
 3=\text{stem pair},\quad 4=\text{first arm},\quad 5=\text{second arm}.
\]
In type 0, reserve $u,e$ along $c_0,c_1$ and $v,f$ along $a_0,a_1$ respectively; the core vertex orders from tip to tip are $(c_0,s_0,c_1)$ and $(a_0,s_1,a_1)$, where the middle incidence denotes the original vertex. In type 1, reserve $u,e$ along $c_0,s_0$ instead, so the first core vertex order is $(c_0,c_1,s_0)$, and interpret its middle incidence at the original cycle root. The second core remains the same. Type 1 is used only in the special outer-endpoint case, with the odd exceptional label at the $c_0$ tip; its adjacent numerical unit is the cycle pair.

The unit lengths for type 0, in the displayed unit-code order, are
\[
 (u+e+1,\ v+f+1,\ m-1-u-e,\ \ell-1,\ r-v,\ s-f).
\]
For type 1 replace the third and fourth entries by $m-1-u$ and $\ell-1-e$. A code in Table~\ref{tab:unified-fork-parity} has groups
\[
 \text{type }\mid\text{unit order }\mid\text{reserve parities }uevf
 \mid\text{four flags }LRjk.
\]
Here $L=0$ means increasing labels along the displayed first core order, $L=1$ decreasing. For the second core $R=0$ means decreasing numerical labels and $R=1$ increasing. The bit $j=0$ assigns $c_0,c_1$ to the first and second cycle halves respectively, and $j=1$ interchanges these assignments. The bit $k$ in the table (unrelated to the primorial parameter) similarly chooses the stem assignment $s_0,s_1$ or $s_1,s_0$.

For clarity the table can be verified as follows. Add the unit lengths in their specified order, starting at $a$, to get every unit's lower and upper labels. For a first core starting at $A$ with order $n=u+e+1$, the three incidence parities are those of $(A,A+u,A+n-1)$ if $L=0$, and $(A+n-1,A+e,A)$ otherwise. For the second core with upper label $B$ and order $n'=v+f+1$, use $(B,B-v,B-n'+1)$ if $R=0$, and if $R=1$ the increasing order is $(B-n'+1,B-n'+1+v,B)$. Use the $j,k$ flags to match the four paired-block endpoints to their roots. In both pairs the far endpoints are just the two outer numerical endpoints of the unit. Check the even-far-endpoint and arm parity conditions of Theorem~\ref{thm:unified-core-completion}. Finally every partial sum of the reserve-coefficient vectors of the listed unit lengths, excluding the complete sum, is nonzero. In type 1 check also that the odd exceptional outer label is on the $c_0$ tip with the cycle unit adjacent, and that the half entered by this tip has odd far endpoint. These are direct integer or parity checks; they are repeated by the supplied verifier.

\begin{table}[htbp]
\centering\scriptsize\setlength{\tabcolsep}{4pt}
\begin{tabular}{c|lll}
\toprule
Input & No outer exception & Left exception & Right exception\\
\midrule
00000 & 0 210345 0001 0100 & 0 401235 0010 0000 & 0 210345 0001 0100\\
00001 & 0 210345 0001 0100 & 0 401235 0100 0000 & 0 210345 0001 0100\\
00010 & 0 210345 0001 0100 & 0 401235 0101 1000 & 0 210345 0001 0100\\
00011 & 0 210345 0001 0000 & 0 401235 0001 0000 & 0 210345 0001 0100\\
00100 & 0 210345 0010 0000 & 0 401235 0100 0000 & 0 210345 0010 0000\\
00101 & 0 210345 0001 0000 & 0 401235 0010 0000 & 0 210345 0001 0000\\
00110 & 0 210345 0001 0100 & 0 401235 0001 0000 & 0 210345 0010 0000\\
00111 & 0 210345 0001 0000 & 0 401235 0101 1000 & 0 210345 0001 0000\\
01000 & 0 210345 0001 0000 & 0 401235 0010 0001 & 0 210345 0001 0000\\
01001 & 0 210345 0000 0000 & 0 401235 0001 0000 & 0 210345 0001 0000\\
01010 & 0 210345 0001 0000 & 0 401235 0001 0101 & 0 210345 0001 0000\\
01011 & 0 210345 0001 0000 & 0 401235 0001 0000 & 0 210345 0001 0000\\
01100 & 0 210345 0001 0100 & 0 401235 0001 0000 & 0 210345 0001 0100\\
01101 & 0 210345 0010 0100 & 0 401235 0010 0001 & 0 210345 0010 0100\\
01110 & 0 210345 0001 0100 & 0 401235 0001 0000 & 0 210345 0001 0100\\
01111 & 0 210345 0001 0000 & 0 401235 0001 0101 & 0 210345 0010 0100\\
10010 & 0 210345 0011 0000 & 0 401325 0101 1000 & 0 210354 0011 0000\\
10011 & 0 210345 0001 0100 & 0 401235 0001 0000 & 0 210345 0001 0100\\
10100 & 0 210345 0011 0000 & 0 401235 0001 0000 & 0 210345 0011 0000\\
10101 & 0 210345 0010 0000 & 0 501234 0010 0100 & 0 210345 0010 0000\\
10110 & 0 210345 0011 0000 & 0 401235 0001 0000 & 0 210345 0011 0000\\
10111 & 0 210345 0001 0100 & 0 401325 0101 1000 & 0 210345 0010 0000\\
11000 & 0 210345 0000 0000 & 0 401235 0010 0000 & 1 413520 0100 1010\\
11001 & 0 210345 0001 0000 & 1 021345 0101 0000 & 0 210345 0001 0000\\
11110 & 0 210345 0011 0000 & 0 401235 0001 0000 & 1 314520 1001 1011\\
11111 & 0 210345 0001 0100 & 1 021345 0101 0100 & 0 210345 0001 0100\\
\bottomrule\end{tabular}
\caption{Positive-stem fork certificates. Input bits are $(m,\ell,r,s,a)$; output groups specify type, unit order, reserve parities and flags.}
\label{tab:unified-fork-parity}
\end{table}

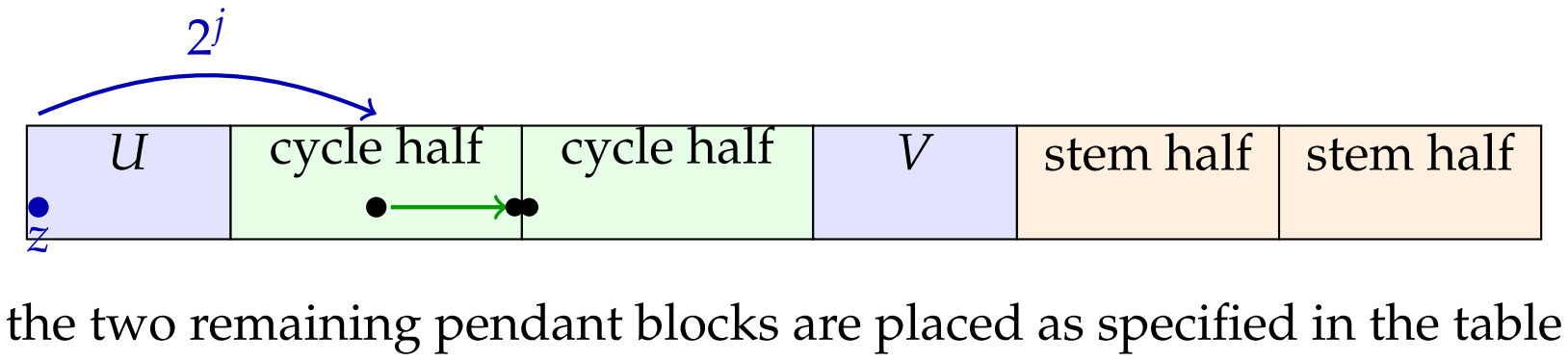
\begin{figure}[htbp]
\centering
\begin{tikzpicture}[font=\small]
\draw[fill=blue!11] (0,0) rectangle (1.4,.78);
\draw[fill=green!10] (1.4,0) rectangle (3.4,.78);
\draw[fill=green!10] (3.4,0) rectangle (5.4,.78);
\draw[fill=blue!11] (5.4,0) rectangle (6.8,.78);
\draw[fill=orange!12] (6.8,0) rectangle (8.6,.78);
\draw[fill=orange!12] (8.6,0) rectangle (10.4,.78);
\node at (.7,.6) {$U$};\node at (2.4,.6) {cycle half};\node at (4.4,.6) {cycle half};
\node at (6.1,.6) {$V$};\node at (7.7,.6) {stem half};\node at (9.5,.6) {stem half};
\fill[blue!70!black] (.08,.22) circle (2pt) node[below] {$z$};
\fill (2.4,.22) circle (2pt);
\draw[->,blue!70!black,thick] (.08,.86) to[bend left=23] node[above] {$2^j$} (2.4,.86);
\draw[->,green!60!black,thick] (2.5,.22)--(3.3,.22);
\fill (3.35,.22) circle (1.8pt);\fill (3.45,.22) circle (1.8pt);\draw[very thick] (3.35,.22)--(3.45,.22);
\node[below] at (5.2,-.3) {the two remaining pendant blocks are placed as specified in the table};
\end{tikzpicture}
\caption[An exceptional odd tip with a dyadic jump]{In one of the type-1 fork layouts, the exterior odd exceptional value $z$ labels a short cycle-stub tip. A power-of-two jump enters the adjacent cycle half at an odd central label. The other five connections use prime jumps. The diagram shows the adjacent-core construction, with the two arm blocks omitted from the display.}
\label{fig:fork-dyadic-exception}
\end{figure}

For a common-root fork ($\ell=0$), use the incidences $c_0,c_1,a_0,a_1$ at the single original vertex. Reserve two distinct incidences, in the order given by the table, with reserves $u,e$. These form the two tips of the path core; the other two incidences use its interior original vertex. Code the incidences by $0,1,2,3$ in the indicated order, and the units by
\[
 0=\text{core},\quad 1=\text{cycle pair},\quad
 2=\text{first arm},\quad 3=\text{second arm}.
\]
The order of the units, the chosen two incidence codes, the two reserve parities and the flags $Lj$ are given in Table~\ref{tab:unified-common-parity}. The first group gives the two reserved incidence codes. The flags specify the consecutive direction and the order of the cycle ends as before. The unit lengths are $u+e+1$, $m-1$ minus the reserves on the cycle ends, and $r,s$ minus their respective reserves (if present). For each row, compute their partial sums from $a$; the reserved incidences receive the two extreme core labels (as ordered by $L$), and the others receive the interior label at position $u$. Check the parity conditions and nonconstant proper boundaries exactly as above. The outer exceptional unit is always a pendant block in this table; no exceptional dyadic tip is needed. The verifier explicitly checks the entries and their affine coefficients.

\begin{table}[htbp]
\centering\scriptsize\setlength{\tabcolsep}{4pt}
\begin{tabular}{c|lll}
\toprule
Input & No outer exception & Left exception & Right exception\\
\midrule
0000 & 02 1032 00 00 & 02 2031 00 00 & 02 1032 00 00\\
0001 & 02 1032 00 00 & 02 2031 00 00 & 02 1032 00 00\\
0010 & 02 1032 00 00 & 02 2031 10 00 & 02 1032 00 00\\
0011 & 02 1032 00 00 & 02 2031 00 00 & 02 1032 01 10\\
0100 & 02 1032 00 00 & 02 2031 00 00 & 02 1032 00 00\\
0101 & 02 1032 00 00 & 02 2031 00 00 & 02 1032 00 00\\
0110 & 02 1032 00 00 & 02 2031 00 00 & 02 1032 00 00\\
0111 & 02 1032 01 10 & 02 2031 10 00 & 02 1032 01 10\\
1010 & 02 1032 01 10 & 02 2031 10 00 & 02 1032 01 10\\
1011 & 02 1032 00 00 & 02 2031 00 00 & 02 1032 00 00\\
1100 & 02 1032 01 10 & 02 2031 00 00 & 03 1023 01 10\\
1101 & 02 1032 00 00 & 03 3021 00 00 & 02 1032 00 00\\
1110 & 02 1032 01 10 & 02 2031 00 00 & 02 1032 01 10\\
1111 & 02 1032 00 00 & 02 2031 10 00 & 02 1032 00 00\\
\bottomrule\end{tabular}
\caption{Common-root certificates. Input bits are $(m,r,s,a)$; output groups specify reserved incidences, unit order, reserve parities and flags.}
\label{tab:unified-common-parity}
\end{table}

\begin{theorem}[All sufficiently long comparable structural paths]\label{thm:all-two-leaf-comparable}
Let $G$ be any connected unicyclic graph with exactly two leaves. Define its structural lengths by the following list:
\[
 \begin{array}{c|c}
 G & \text{structural lengths}\\\hline
 A_{m,d;r,s} & d,\ m-d,\ r,\ s\\
 F_{m,\ell;r,s},\ \ell\ge1 & m,\ \ell,\ r,\ s\\
 F_{m,0;r,s} & m,\ r,\ s .
 \end{array}
\]
Write $h$ for the smallest and $T$ for the largest of these lengths. If
\[
 \boxed{\quad h\ge30000,\quad T\le10h,\quad}
\]
then
\[
 \boxed{\quad G\text{ is uniformly prime}\quad\Longleftrightarrow\quad
 \alpha(G)\ge\lceil |V(G)|/2\rceil.\quad}
\]
Moreover, for some absolute constant $C_5$, the same equivalence holds when $T$ is sufficiently large and $h\ge C_5T^{0.525}$, without a restriction on the ratio $T/h$.
\end{theorem}
\begin{proof}
Necessity is Theorem~\ref{uni:thm:alpha}. For distinct roots, the parity choices of Lemma~\ref{lem:four-path-parities} give layouts for Theorem~\ref{thm:unified-core-completion}: the proper prefix reserve vectors are nonzero since the first and last pendant blocks are separated from their cores and $\lambda+\rho>0$. More explicitly, in the natural arm order the five proper partial sums of reserve terms are $-u$, $e$, $\lambda e-\rho f$, $-f$, $v$; in the exchanged order they are $-v$, $u-v+e$, $u-v+\lambda e-\rho f$, $u-v-f$, $u$. Thus all are nonconstant. The larger reserve choice sets $[8,27]$ keep the same parities. Alternatively apply the earlier direct construction in Theorem~\ref{thm:four-comparable-paths} and Corollary~\ref{cor:four-paths-short-interval}.

For the admissible positive-stem forks of Proposition~\ref{prop:two-leaf-alpha}, Table~\ref{tab:unified-fork-parity} covers the 26 possible length/start parity combinations and three outer-exception designations. The layout checks above give every hypothesis of Theorem~\ref{thm:unified-core-completion}. For common-root forks the analogous 14 input combinations and three exceptional designations are covered by Table~\ref{tab:unified-common-parity}. The structural paths and stubs give exactly the graph in each case, so the completion theorem proves both sufficient length regimes.

The table entries, nonconstant boundaries, and special dyadic-tip parities are independently checked in \texttt{verify\_unified\_completion.py}, along with the actual prime windows and complete sample labelings. Necessity and sufficiency establish the equivalence.
\end{proof}

\begin{figure}[htbp]
\centering
\begin{tikzpicture}[font=\small,dot/.style={circle,fill=black,inner sep=1.7pt},root/.style={circle,fill=blue!70!black,inner sep=2.6pt}]
\begin{scope}
\node[root] (u) at (0,0) {};
\draw[green!60!black,thick] (u) to[bend right=30] (-.8,-.85);
\node[dot] at (-.8,-.85) {};\draw[green!60!black,thick] (-.8,-.85)--(-.45,-1.25);
\node[dot] at (-.45,-1.25) {};\node at (0,-1.4) {$\cdots$};\node[dot] at (.45,-1.25) {};
\draw[green!60!black,thick] (.45,-1.25)--(.8,-.85);\node[dot] at (.8,-.85) {};
\draw[green!60!black,thick] (.8,-.85) to[bend right=30] (u);
\draw (u)--(-.75,.62)--(-1.25,.82);\node[dot] at (-.75,.62) {};\node[dot] at (-1.25,.82) {};
\node at (-1.65,.9) {$\cdots$};\node[dot] at (-2.02,.96) {};
\draw (u)--(.75,.62)--(1.25,.82);\node[dot] at (.75,.62) {};\node[dot] at (1.25,.82) {};
\node at (1.65,.9) {$\cdots$};\node[dot] at (2.02,.96) {};
\node at (0,.96) {$r=s=h$};\node[below] at (0,-1.63) {$F_{2h,0;h,h}$};
\end{scope}
\begin{scope}[xshift=6.2cm]
\node[root] (u) at (0,-.2) {};
\draw[green!60!black,thick] (u) to[bend right=30] (-.7,-.95);
\node[dot] at (-.7,-.95) {};\draw[green!60!black,thick] (-.7,-.95)--(-.4,-1.35);
\node[dot] at (-.4,-1.35) {};\node at (0,-1.48) {$\cdots$};\node[dot] at (.4,-1.35) {};
\draw[green!60!black,thick] (.4,-1.35)--(.7,-.95);\node[dot] at (.7,-.95) {};
\draw[green!60!black,thick] (.7,-.95) to[bend right=30] (u);
\draw[orange!85!black,thick] (u)--(0,.2);\node[dot] at (0,.2) {};
\node at (0,.53) {$\cdots$};\draw[orange!85!black,thick] (0,.86)--(0,1.12);
\node[root] (v) at (0,1.12) {};
\draw (v)--(-.65,1.52)--(-1.1,1.65);\node[dot] at (-.65,1.52) {};\node[dot] at (-1.1,1.65) {};
\node at (-1.45,1.73) {$\cdots$};\node[dot] at (-1.78,1.78) {};
\draw (v)--(.65,1.52)--(1.1,1.65);\node[dot] at (.65,1.52) {};\node[dot] at (1.1,1.65) {};
\node at (1.45,1.73) {$\cdots$};\node[dot] at (1.78,1.78) {};
\node at (1.25,.38) {$\ell=h$};\node[below] at (0,-1.72) {$F_{2h,h;h,h}$};
\end{scope}
\end{tikzpicture}
\caption[Common-root and off-cycle forks in the comparable regime]{For every $h\ge30000$, both $F_{2h,0;h,h}$ (left) and $F_{2h,h;h,h}$ (right) are uniformly prime by Theorem~\ref{thm:all-two-leaf-comparable}. The dotted portions denote the remaining vertices of the indicated paths. Together with Figure~\ref{fig:four-equal-paths}, these cover all three structural forms with comparable lengths.}
\label{fig:unified-comparable-forks}
\end{figure}
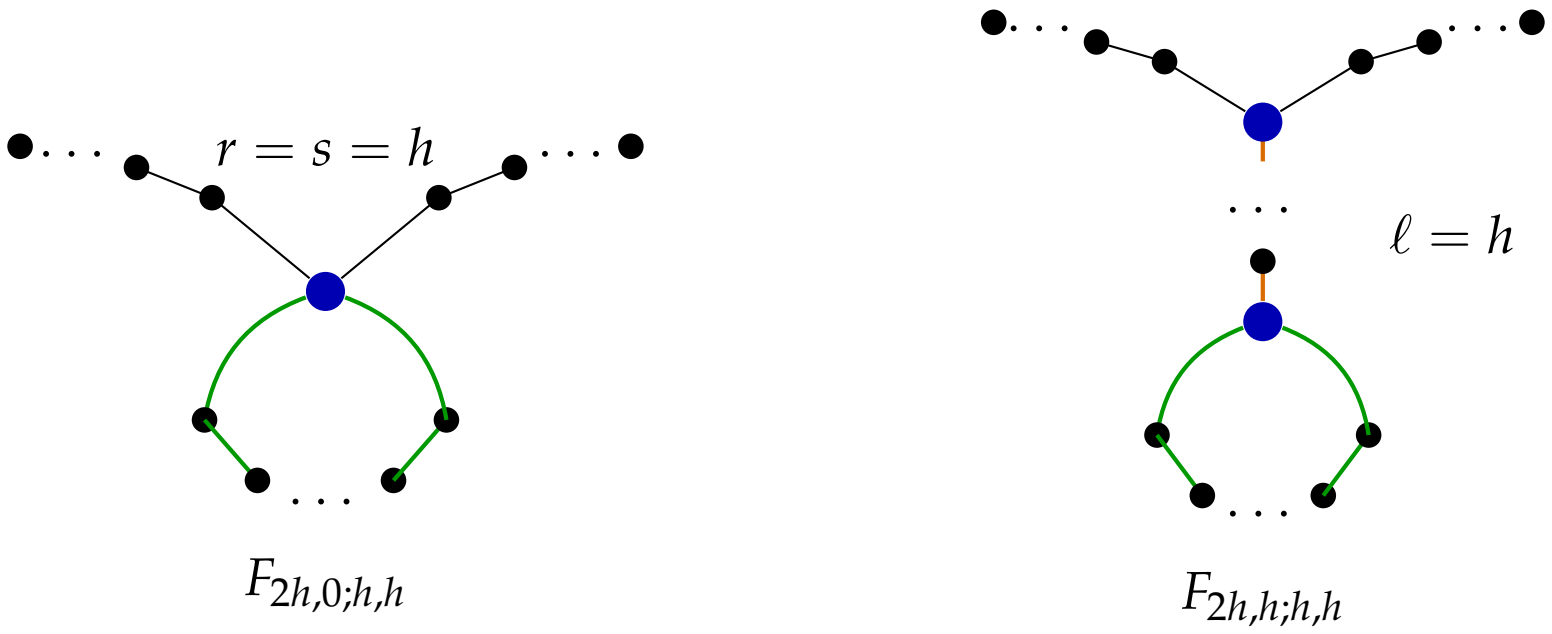

\Needspace{5\baselineskip}
\begin{corollary}[Localization of every large counterexample]\label{cor:unified-counterexample-location}
For some absolute constant $C_5$, every counterexample to the independence criterion for connected two-leaf unicyclic graphs with sufficiently large largest structural length $T$ must have a structural length less than $C_5T^{0.525}$. In particular no family of counterexamples can have all structural lengths growing comparably to its order.
\end{corollary}
\begin{proof}
The first statement is Theorem~\ref{thm:all-two-leaf-comparable}. There are at most four lengths with sum equal to the order, so $T$ tends to infinity with the order. If all lengths are bounded below by a positive fixed multiple of the order, then $h\gg T$, contradicting $h<C_5T^{0.525}$ eventually.
\end{proof}

This gives a unified comparable-length classification under the stated hypotheses. In particular the shorter structural lengths in a prospective counterexample may still grow sublinearly. The long-arm, long-stem and large-cycle results in earlier sections are still needed for unbalanced parameter regimes; the present theorem complements them rather than replacing their stronger bounds in those regimes.

\chapter{Short-path absorption and two-leaf classifications}\label{nav:chap:global-classification}

Sections~\ref{nav:sec:short-connector}--\ref{nav:sec:effective-two-leaf} establish the absorption methods and explicit global reduction for the two-leaf forms. The next two sections complete the even-cycle fork and common-root classifications, culminating in Corollary~\ref{cor:all-common-and-stem}. Section~\ref{nav:sec:distinct-root-families} treats distinct roots, including the adjacent-root arithmetic families.

\section{Absorbing a short connecting path}\label{nav:sec:short-connector}
The preceding section treats all sufficiently long structural paths simultaneously. We now remove the lower bound on the arc joining two distinct cycle roots, or on the stem joining a cycle root to an off-cycle branch. This covers a mixed regime not accessible from a bounded-core argument alone. The central observation is that a long consecutive core may have attachment labels whose variation is bounded independently of its length.

\subsection{Merged path cores and root-specific windows}
Write $D,L,r,s$ for the four lengths in either of the following two forms:
\[
 A_{D+L,D;r,s}\quad (1\le D\le L),\qquad
 F_{L,D;r,s}\quad (D\ge1).
\]
In the first form, $D$ is the shorter cycle arc and $L$ the longer arc; in the second, $D$ is the stem and $L$ the cycle length. Put
\[
 h=\min(L,r,s),\qquad T=\max(D,L,r,s),\qquad N=D+L+r+s.
\]
After deleting the internal vertices of the long arc or cycle, the short connecting path of length $D$ joins two vertices that each have two remaining path incidences. Denote the two ends of the long arc or cycle by $c_0,c_1$ and the pendant arms by $a_0,a_1$. In the distinct-root form the ordered lists of incidences at the two ends of the connecting path are $(c_0,a_0)$ and $(c_1,a_1)$; in the fork form they are $(c_0,c_1)$ and $(a_0,a_1)$.

Reserve a stub of length $u$ on one of the first list's incidences and a stub of length $e$ on one of the second list's incidences. The two stubs and the entire connecting path give a single path core of order $n=D+u+e+1$. The remaining four attachments are at its two tips and its original two branch vertices, at positions $0,u,u+D,u+D+e$ in the core. Its unreserved cycle or arc vertices form a pair of blocks split as in Section~\ref{nav:sec:unified-completion}; each pendant remainder is one block. Thus there are four units: $0$ is the merged core, $1$ the paired long arc or cycle, $2$ the first arm, and $3$ the second arm. If $w(x)$ is the length reserved on incidence $x$ (zero if unreserved), their orders are
\[
 (D+u+e+1,\ L-1-w(c_0)-w(c_1),\ r-w(a_0),\ s-w(a_1)).
\]

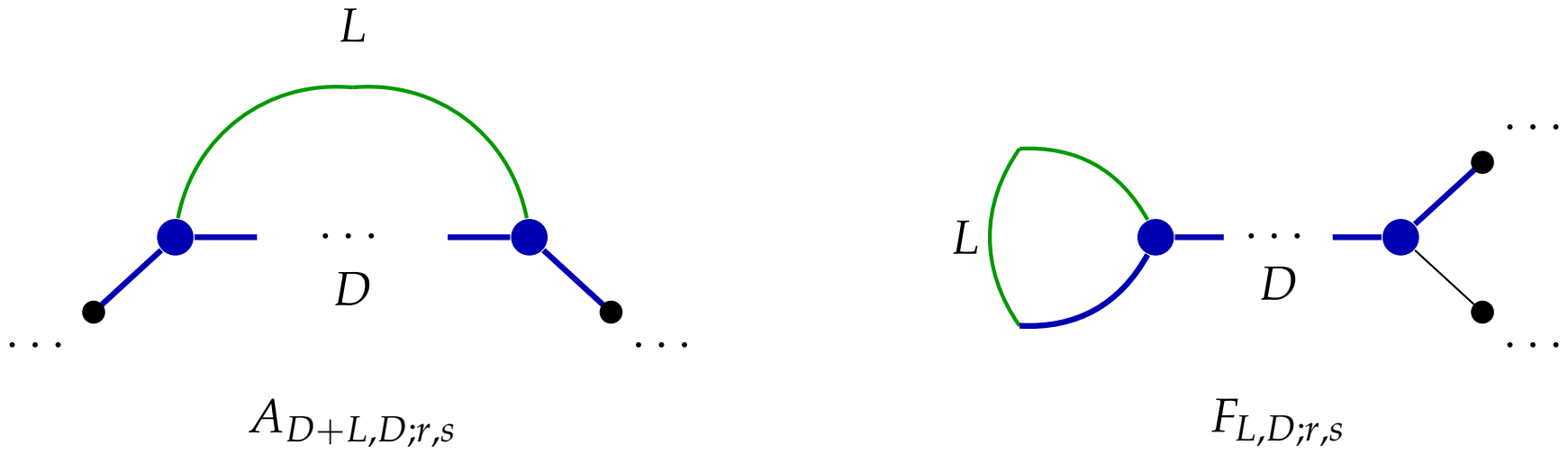
\begin{figure}[htbp]
\centering
\begin{tikzpicture}[font=\small,dot/.style={circle,fill=black,inner sep=1.7pt},root/.style={circle,fill=blue!70!black,inner sep=2.7pt}]
\begin{scope}
\node[root] (a) at (0,0) {};\node[root] (b) at (2.6,0) {};
\draw[blue!70!black,very thick] (a)--(.6,0);\node at (1.3,0) {$\cdots$};\draw[blue!70!black,very thick] (2,0)--(b);
\draw[green!60!black,thick] (a) to[bend left=42] (1.3,1.1);\draw[green!60!black,thick] (1.3,1.1) to[bend left=42] (b);
\node[above] at (1.3,1.3) {$L$};\node[below] at (1.3,-.12) {$D$};
\draw[blue!70!black,very thick] (a)--(-.6,-.55);\draw[blue!70!black,very thick] (b)--(3.2,-.55);
\node[dot] at (-.6,-.55) {};\node[dot] at (3.2,-.55) {};
\node at (-1,-.8) {$\cdots$};\node at (3.6,-.8) {$\cdots$};
\node[below] at (1.3,-1.05) {$A_{D+L,D;r,s}$};
\end{scope}
\begin{scope}[xshift=7.2cm]
\node[root] (a) at (0,0) {};\node[root] (b) at (1.8,0) {};
\draw[blue!70!black,very thick] (a)--(.5,0);\node at (.9,0) {$\cdots$};\draw[blue!70!black,very thick] (1.3,0)--(b);\node[below] at (.9,-.08) {$D$};
\draw[green!60!black,thick] (a) to[bend right=32] (-1,.65);\draw[green!60!black,thick] (-1,.65) to[bend right=35] (-1,-.65);\draw[blue!70!black,very thick] (-1,-.65) to[bend right=32] (a);
\node at (-1.4,0) {$L$};
\draw[blue!70!black,very thick] (b)--(2.4,.55);\draw (b)--(2.4,-.55);
\node[dot] at (2.4,.55) {};\node[dot] at (2.4,-.55) {};\node at (2.8,.8) {$\cdots$};\node at (2.8,-.8) {$\cdots$};
\node[below] at (.9,-1.05) {$F_{L,D;r,s}$};
\end{scope}
\end{tikzpicture}
\caption[Merged cores on a short arc and a short stem]{The short connecting path is absorbed into a single blue path core together with two reserved stubs. The remaining long paths are completed by one paired block and two pendant blocks. The drawing is schematic; the stubs and the dotted portions represent paths of the specified lengths as specified in the construction.}
\label{fig:merged-connector-cores}
\end{figure}

We use two core-labeling modes. Mode 0 labels the whole core consecutively, with the direction chosen in the layout. Each reserve has ten possible values of its prescribed parity in $[8,27]$. Mode 1 uses $u$ in that same range and
\[
 e\in\{2^j-1:1\le j\le10\}.
\]
If the core interval is $[B,B+n-1]$, label the first $u+D$ vertices increasingly by $B,\ldots,B+u+D-1$, and the last $e+1$ decreasingly by $B+n-1,\ldots,B+u+D$. The nonconsecutive join has difference $e+1$, a power of two. The two joining labels must be odd; a layout can also reflect all labels in the core interval (replace $x$ by $2B+n-1-x$). The four attachment labels in mode 1 before reflection are
\[
 (B,\ B+u,\ B+n-1,\ B+u+D).
\]
They are at the four positions listed above, regardless of the reserve sizes. In particular the two extreme numerical labels of the core are attachment labels even in this mode. All ordinary attachment labels and proper unit boundaries are required to be nonconstant affine functions of the two reserves; an exceptional outer tip in mode 0 is the only permitted exception to nonconstancy. The following figure depicts the mode-1 join.

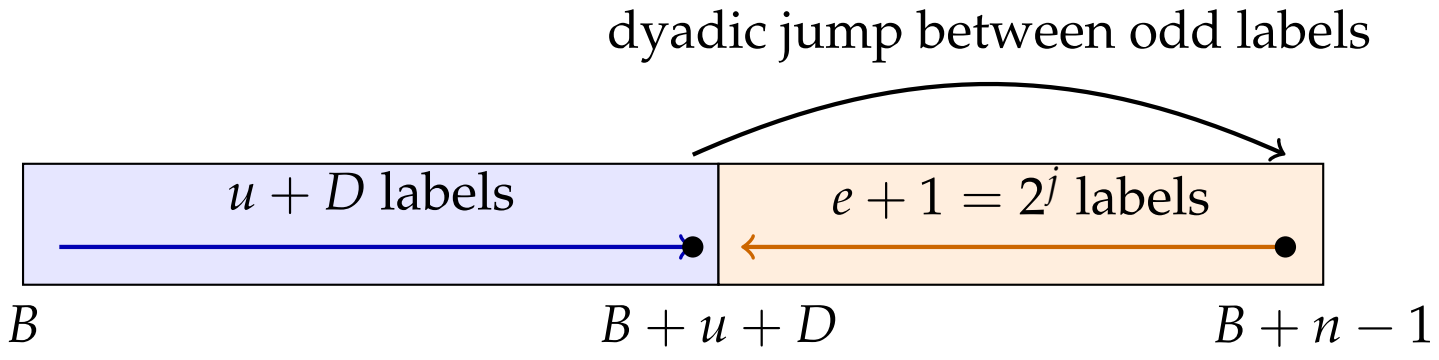
\begin{figure}[htbp]
\centering
\begin{tikzpicture}[font=\small]
\draw[fill=blue!10] (0,0) rectangle (4.6,.8);
\draw[fill=orange!13] (4.6,0) rectangle (8.6,.8);
\node at (2.3,.61) {$u+D$ labels};\node at (6.6,.61) {$e+1=2^j$ labels};
\draw[->,thick,blue!70!black] (.24,.25)--(4.43,.25);
\draw[->,thick,orange!80!black] (8.35,.25)--(4.75,.25);
\fill (4.43,.25) circle (2pt);\fill (8.35,.25) circle (2pt);
\draw[->,thick] (4.43,.86) to[bend left=24] node[above] {dyadic jump between odd labels} (8.35,.86);
\node[below] at (0,0) {$B$};\node[below] at (4.6,0) {$B+u+D$};\node[below] at (8.6,0) {$B+n-1$};
\end{tikzpicture}
\caption[An odd--odd join within the merged core]{Mode 1 reverses the final block of power-of-two order. When the two joining labels are odd, this produces a coprime edge and changes the parity of the second branch label. Reflection of the whole core is also available.}
\label{fig:merged-core-dyadic-join}
\end{figure}

\begin{lemma}[Root-specific prime windows]\label{lem:merged-root-windows}
Suppose $D\le h/3$, $h\ge30000$, $T\le10h$, and choose a layout with the preceding reserve sets. For every ordinary attachment there is a quartet of distinct primes exceeding $3300$ such that the jumps from its actual root label, in the direction of its target block, land at distance at least $2k$ from both target endpoints, for every reserve tuple. Here $k$ is as in Lemma~\ref{lem:strong-primorial-k}. The same holds for sufficiently large $T$ when $D\le h/3$ and $h\ge C_6T^{0.525}$ with $C_6$ sufficiently large.
\end{lemma}
\begin{proof}
Each reserve occurs positively in the core order and negatively in exactly one other unit order. Consequently any unit boundary has reserve coefficients in $\{-1,0,1\}$. Its variation is at most $1040=18+1022$; the internal half-pair boundary is the rounded average of its unit boundaries and has the same bound (all selected parities are fixed). Each attachment label is the core's lower label plus a constant and a sum of a subset of the reserves, both before and after reflection in the two modes. The core's lower label has coefficient $0$ or $-1$ in each reserve. Hence each attachment label also varies over a range of diameter at most $1040$, irrespective of $D$. This last bound concerns one specified attachment, not the set of all core labels.

A noncore block has order at least $h/2-526$, since at most $1050$ vertices are reserved and a paired unit loses one more vertex before halving. For a fixed root $x$ and a target interval $[b,c]$ to its right the central jump window is $[b-x+2k,c-x-2k]$; on the left it is $[x-c+2k,x-b-2k]$. Its length is at least $h/2-527-4k$. Each endpoint of this window varies by at most $2080$. Intersecting over all reserve tuples and raising its lower endpoint to $3300$ loses at most $4160+3300$ in length. The common window therefore has length at least
\[
 h/2-7987-4k.
\]
In the explicit regime $N\le31h$ and $k\le K(h)=\max(100,2\log(62h)+2)$. At $h=30000$ this lower bound is $6613>h/5$, and $7987/h$ and $K(h)/h$ decrease thereafter. The upper endpoint is at most $N-1$. If the lower endpoint is less than $50000$, four applications of Lemma~\ref{lem:explicit-small-relative-prime} require less than $1620$ in length. Otherwise four applications of Lemma~\ref{lem:four-path-prime-gap} require less than $31h((1.001)^4-1)<h/5$. The four primes exist. In the asymptotic regime the common window still has length at least $h/5$, since $k=O(\log T)$; its endpoint is $O(T)$. Baker--Harman--Pintz~\cite{BakerHarmanPintz2001} on four disjoint subintervals supplies the quartet as before.
\end{proof}

\subsection{Layout certificates for the merged core}
The parity certificates below use the input bits $(D,L,r,s,a)$, with $a$ the first label of the full interval. The three columns refer to no exceptional outer label, exceptional first label, and exceptional last label, in that order. A cell has the format
\[
 \text{mode}\mid \text{stub choices}\mid\text{unit order}
 \mid\text{reserve parities}\mid\text{two flags}.
\]
A stub choice of $0$ or $1$ selects the first or second incidence in the appropriate list above. The four-digit unit order is numerical increasing order of intervals. The reserve bits refer to $u,e$; in mode 1 the latter is always odd. The first flag $0$ uses the stated core labeling and $1$ reflects it; the second flag $0$ assigns $c_0,c_1$ to the first and second halves of unit 1, and $1$ exchanges them.

For each cell compute the four unit orders and lower labels by partial sums. For mode 0 the four attachments before reflection have labels $B,B+u,B+u+D,B+n-1$; for mode 1 use the formula above. Check the following conditions:
\begin{enumerate}
\item Every proper unit boundary and every ordinary attachment label has nonzero reserve-coefficient vector. The core is an interior unit, except for the permitted odd exceptional outer tip.
\item Each even far endpoint of a paired half has an odd root. An odd-length even-start pendant block, or an even-length pendant block with an exceptional odd outer endpoint, has an odd root.
\item If the exceptional value is a full outer endpoint, its unit is pendant, except when the core is exterior. In this exception (mode 0), that value is odd, labels the tip whose paired half is numerically adjacent to the core, and this half has odd far endpoint.
\item In mode 1 both labels at the internal dyadic join are odd.
\end{enumerate}
All these conditions are integer affine-coefficient or parity tests. In particular, changing either reserve by two tests its coefficient (the mode-1 set still consists exclusively of odd values). The complete lists follow; the parity combinations omitted in each are precisely those failing Proposition~\ref{prop:two-leaf-alpha}. The three mode-1 entries are needed for the odd-cycle, odd-short-arc, two-odd-arm case with an even interval start.

\begin{table}[htbp]
\centering\scriptsize\setlength{\tabcolsep}{4pt}
\begin{tabular}{c|lll}
\toprule
Input & No outer exception & Left exception & Right exception\\
\midrule
00000 & 0 01 1023 00 10 & 0 01 3021 00 00 & 0 01 1023 00 10\\
00001 & 0 01 1023 00 10 & 0 01 3021 00 00 & 0 01 1023 00 10\\
00010 & 0 01 1023 00 10 & 0 01 3021 00 00 & 0 01 1023 00 10\\
00011 & 0 01 1023 00 10 & 0 01 3021 00 00 & 0 01 1023 00 10\\
00100 & 0 01 1023 00 10 & 0 01 3021 10 00 & 0 01 1023 00 10\\
00101 & 0 01 1023 00 10 & 0 01 3021 00 00 & 0 01 1023 01 10\\
00110 & 0 01 1023 00 10 & 0 01 3021 00 00 & 0 01 1023 00 10\\
00111 & 0 01 1023 01 10 & 0 01 3021 10 00 & 0 01 1023 01 10\\
01010 & 0 01 1023 01 10 & 0 01 3021 00 00 & 0 10 1032 10 00\\
01011 & 0 01 1023 00 10 & 0 10 2031 00 10 & 0 01 1023 00 10\\
01100 & 0 01 1023 01 10 & 0 01 3021 10 00 & 0 01 1023 01 10\\
01101 & 0 01 1023 00 10 & 0 01 3021 00 00 & 0 01 1023 00 10\\
01110 & 0 01 1023 01 10 & 0 01 3021 00 00 & 0 01 1023 01 10\\
01111 & 0 01 1023 00 10 & 0 01 3021 10 00 & 0 01 1023 00 10\\
10010 & 0 01 1023 11 10 & 0 01 3021 01 00 & 0 01 3210 11 11\\
10011 & 0 01 1023 01 10 & 0 01 0123 11 00 & 0 01 1023 01 10\\
10100 & 0 01 3021 01 00 & 0 01 3021 01 00 & 0 01 3210 00 11\\
10101 & 0 01 1023 00 10 & 0 01 0123 00 00 & 0 01 1023 00 10\\
10110 & 1 01 1023 01 10 & 1 01 3021 11 00 & 1 01 1023 01 10\\
10111 & 0 01 1023 00 10 & 0 01 3021 01 00 & 0 01 1023 00 10\\
11000 & 0 01 1023 00 10 & 0 01 3021 00 01 & 0 01 1023 01 11\\
11001 & 0 01 1023 00 10 & 0 01 3021 01 00 & 0 01 1023 00 10\\
11010 & 0 01 1023 01 11 & 0 01 3021 01 00 & 0 01 1023 01 11\\
11011 & 0 01 1023 00 10 & 0 01 3021 00 01 & 0 01 1023 00 10\\
11100 & 0 01 1023 00 10 & 0 01 3021 01 01 & 0 01 1023 00 10\\
11101 & 0 01 1023 00 10 & 0 01 3021 01 01 & 0 01 1023 00 10\\
11110 & 0 01 1023 00 10 & 0 01 3021 01 01 & 0 01 1023 00 10\\
11111 & 0 01 1023 00 10 & 0 01 3021 01 01 & 0 01 1023 00 10\\
\bottomrule\end{tabular}
\caption{Merged-core layouts for distinct cycle roots. Input bits are $(D,L,r,s,a)$.}
\label{tab:merged-A}
\end{table}

\begin{table}[htbp]
\centering\scriptsize\setlength{\tabcolsep}{4pt}
\begin{tabular}{c|lll}
\toprule
Input & No outer exception & Left exception & Right exception\\
\midrule
00000 & 0 00 1032 00 10 & 0 00 2031 00 00 & 0 00 1032 00 10\\
00001 & 0 00 1032 00 10 & 0 00 2031 00 00 & 0 00 1032 00 10\\
00010 & 0 00 1032 00 10 & 0 00 2031 10 00 & 0 00 1032 00 10\\
00011 & 0 00 1032 00 10 & 0 00 2031 00 00 & 0 00 1032 01 10\\
00100 & 0 00 1032 00 10 & 0 00 2031 00 00 & 0 00 1032 00 10\\
00101 & 0 00 1032 00 10 & 0 00 2031 00 00 & 0 00 1032 00 10\\
00110 & 0 00 1032 00 10 & 0 00 2031 00 00 & 0 00 1032 00 10\\
00111 & 0 00 1032 01 10 & 0 00 2031 10 00 & 0 00 1032 01 10\\
01010 & 0 00 1032 01 10 & 0 00 2031 10 00 & 0 00 1032 01 10\\
01011 & 0 00 1032 00 10 & 0 00 2031 00 00 & 0 00 1032 00 10\\
01100 & 0 00 1032 01 10 & 0 00 2031 00 00 & 0 01 1023 01 10\\
01101 & 0 00 1032 00 10 & 0 01 3021 00 00 & 0 00 1032 00 10\\
01110 & 0 00 1032 01 10 & 0 00 2031 00 00 & 0 00 1032 01 10\\
01111 & 0 00 1032 00 10 & 0 00 2031 10 00 & 0 00 1032 00 10\\
10000 & 0 00 1032 01 10 & 0 00 2031 01 00 & 0 00 1032 01 10\\
10001 & 0 00 1032 00 10 & 0 00 2031 01 00 & 0 00 1032 01 10\\
10010 & 0 00 1032 10 11 & 0 00 2031 00 00 & 0 00 1032 11 10\\
10011 & 0 00 1032 10 11 & 0 00 2031 10 01 & 0 00 1032 10 11\\
10100 & 0 00 1032 01 10 & 0 00 2031 01 00 & 0 00 1032 01 10\\
10101 & 0 00 1032 01 10 & 0 00 2031 01 00 & 0 00 1032 01 10\\
10110 & 0 00 1032 11 10 & 0 00 2031 10 01 & 0 00 1032 11 10\\
10111 & 0 00 1032 01 10 & 0 00 2031 00 00 & 0 00 1032 10 11\\
11000 & 0 00 1032 00 10 & 0 00 2031 01 00 & 0 00 2310 00 11\\
11001 & 0 00 1032 01 10 & 0 00 0132 00 00 & 0 00 1032 01 10\\
11110 & 0 00 2031 10 00 & 0 00 2031 10 00 & 0 00 2310 11 11\\
11111 & 0 00 1032 11 10 & 0 00 0132 11 00 & 0 00 1032 11 10\\
\bottomrule\end{tabular}
\caption{Merged-core layouts for a positive stem. Input bits are $(D,L,r,s,a)$.}
\label{tab:merged-F}
\end{table}

\begin{theorem}[Completion with a short connecting path]\label{thm:merged-connector}
For either graph form above, suppose $D\le h/3$, $h\ge30000$, $T\le10h$. Then $G$ is uniformly prime if and only if $\alpha(G)\ge\lceil N/2\rceil$. The same equivalence holds for sufficiently large $T$ if $D\le h/3$ and $h\ge C_6T^{0.525}$.
\end{theorem}
\begin{proof}
Necessity is Theorem~\ref{uni:thm:alpha}. For an admissible graph and any interval choose the table cell determined by the parities and exceptional outer endpoint, where $z$ is the unique multiple of $Q_k$ if present. Lemma~\ref{lem:merged-root-windows} gives a prime quartet for each ordinary attachment. A label divisible by at least three primes in its quartet is weak. Since the possible labels of one attachment have diameter at most $1040$ and any two sets of three among four primes intersect, at most one possible label is weak.

Exclude that value at each ordinary attachment, exclude $z$ at the two labels flanking every proper unit boundary, and exclude $z$ at the two attachment labels that are not the numerical extremes of the core. At most four weak-label exclusions, three proper-boundary exclusions (one flanking label of the correct parity per boundary), and two internal exceptional-label exclusions result. Every exclusion is a nonconstant affine equality by the layout tests, except that the permitted special exterior tip is not subject to either a weak or an exceptional-label exclusion. The other numerical extreme of the core is protected by its proper boundary; when the core is interior both are protected. Each nonconstant affine equality eliminates at most ten of the hundred reserve tuples, even for the dyadic reserve set, because at least one coefficient is nonzero. Hence a tuple avoiding all exclusions exists. No independent permutation at the two branching vertices is needed, even if their distance is one.

The core itself is coprimely labeled, consecutively in mode 0 and with one coprime dyadic join in mode 1. Choose ordinary prime jumps and directed half-paths exactly as in Theorem~\ref{thm:unified-core-completion}. The proper-boundary exclusions and the outer-unit condition ensure the far endpoints of the paired halves are nonexceptional. At least two primes in each ordinary quartet do not divide its root, and one avoids the exceptional neighbor of the landing. If an exterior exceptional odd tip is used, the adjacent half has order $J\ge h/2-526$, and the jump window contains $[n+2k,n+J-1-2k]$. Since $n\le D+1051$ and $D\le h/3$, we have $J\ge n+6k+1$: in the explicit regime it follows from $h/6\ge1578+6K(h)$, true at $30000$ and thereafter, and in the asymptotic regime from $k=O(\log T)$. A power of two in this interval gives an odd central landing on a half with odd far endpoint; $z$ is in the core, not in that half. The directed-path lemma applies. The paired halves join at their consecutive inner endpoints, and pendant paths are completed using Theorem~\ref{thm:central-even-path} and interval Hamiltonicity as in the preceding section. These blocks together with the core partition the full interval and realize precisely the four structural lengths.

The tables have $162$ cells. The verifier \texttt{verify\_merged\_connector.py} checks the affine conditions, parity tests, prime windows, exceptional choices and complete sample labelings. The symbolic argument applies to all starts, not just the sample intervals.
\end{proof}

\subsection{Removing the size condition on the connecting path}
A sharper window estimate for the original bounded cores allows the two regimes to overlap at $D=h/3$.

\Needspace{5\baselineskip}
\begin{lemma}[Sharper windows for the bounded cores]\label{lem:sharper-bounded-windows}
For the layouts of Section~\ref{nav:sec:unified-completion}, let $b$ be the smallest of all structural lengths. Suppose $b\ge10000$. The common window for each ordinary attachment, before raising its lower endpoint to $3300$, has length at least
\[
 b/2-371-4k.
\]
The diameter of any possible core-label range is at most $126$.
\end{lemma}
\begin{proof}
Each of the at most four reserves varies by at most $18$ and contributes positively to one core unit and negatively to one other unit. Every proper unit boundary therefore varies by at most $72$; the same holds for a paired-half boundary, the rounded average of its unit's endpoints in boundary coordinates. A core has order at most $55$, so its possible labels have diameter at most $72+54=126$. Each fixed common window for all labels of that core has length at least $b/2-28-55-4k$, as in Theorem~\ref{thm:unified-core-completion}. Its endpoints vary by at most $144$ each, and intersection loses at most $288$. This gives the stated bound.
\end{proof}

\begin{theorem}[Three long paths suffice]\label{thm:three-long-paths}
For $A_{D+L,D;r,s}$ with $1\le D\le L$ or $F_{L,D;r,s}$ with $D\ge1$, write $h=\min(L,r,s)$ and $T=\max(D,L,r,s)$. If $h\ge30000$ and $T\le10h$, then
\[
 \boxed{G\text{ is uniformly prime}\quad\Longleftrightarrow\quad
 \alpha(G)\ge\lceil N/2\rceil.}
\]
There is no lower bound on the short arc or stem $D$ beyond $D\ge1$. Moreover, for sufficiently large $T$, the same equivalence holds if $h\ge C_7T^{0.525}$, for a sufficiently large absolute constant $C_7$, with no ratio restriction. For a common-root fork $F_{L,0;r,s}$ the conclusion with the same $h,T$ follows directly from Theorem~\ref{thm:all-two-leaf-comparable}.
\end{theorem}
\begin{proof}
Theorem~\ref{thm:merged-connector} handles $D\le h/3$. If $D\ge h$, the original three-form theorem applies with minimum $h$. For $h/3\le D\le h$, use its layouts but apply Lemma~\ref{lem:sharper-bounded-windows} with $b=D$. We have $N\le31h$, $k\le K(h)$ as before. Before raising its lower endpoint, each window has length at least $h/6-371-4K(h)$. This is at least $4229$ at $h=30000$, and divided by $h$ it is increasing. If its lower endpoint is less than $3300$, raising to $3300$ loses at most $3300$, leaving at least $929$, more than the length needed for four successive prime intervals of ratio $1.008$ starting at $3300$. If its lower endpoint lies in $[3300,50000)$, the original length exceeds $1620$, again sufficient. Otherwise $31((1.001)^4-1)<4229/30000$ guarantees a prime quartet by the smaller relative-gap bound. All primes exceed $3300$, so the weak-value and boundary exclusions are unchanged. The special exterior tip, if needed, has core order at most $55$ and adjacent half length at least $D/2-28\ge h/6-28>55+6k+1$. Thus all the remaining parts of the original completion proof apply. Necessity is unchanged.

For the asymptotic condition, when $D\ge h/3$ the minimum structural length is at least $h/3$, so taking $C_7\ge3C_5$ gives Theorem~\ref{thm:all-two-leaf-comparable}; when $D\le h/3$ take $C_7\ge C_6$ and apply the merged-core theorem. This proves the stated equivalence in both regimes.
\end{proof}

\begin{corollary}[A stronger localization of counterexamples]\label{cor:three-long-localization}
For some absolute constant $C_7$, a counterexample to the two-leaf independence criterion with sufficiently large maximum structural length $T$ has at least one of the two arms, the longer cycle arc (distinct roots), or the cycle length (fork forms) less than $C_7T^{0.525}$. In particular a single short stem or short connecting arc, by itself, can no longer produce a counterexample if the other three lengths grow comparably to $T$.
\end{corollary}
\begin{proof}
Apply Theorem~\ref{thm:three-long-paths} contrapositively. The final assertion holds because lengths bounded below by a positive fixed multiple of $T$ eventually exceed $C_7T^{0.525}$.
\end{proof}
The remaining asymptotic cases must therefore involve a short arm or a short cycle (in a fork) or a short longer arc (in the distinct-root form). The previous long-arm, long-stem and long-cycle theorems continue to handle additional unbalanced regimes. The new result does not yet give a finite global reduction.

\section{Absorbing a short pendant arm and a global common-root reduction}\label{nav:sec:short-arm}
The preceding two sections remove the lower bound on a connecting arc or stem. We now study a short pendant arm. A path core can absorb its entire length; for a common root, a second core at the other leaf makes it possible to use a paired block for the long arm. Combined with the dominant-length results, this gives a complete asymptotic independence classification for common-root two-leaf unicyclic graphs.

\subsection{A directed path with an exceptional odd far endpoint}
The restriction on an exceptional far endpoint in Lemma~\ref{lem:directed-central-path} can be relaxed in one further case.

\begin{lemma}[Exceptional odd far endpoint]\label{lem:directed-odd-exception}
Let $k\ge12$ be even, $Q_k>c-b$, and let $c$ be an odd multiple of $Q_k$. If $y$ is even and $\min(y-b,c-y)\ge2k$, the coprimality graph on $[b,c]$ has a Hamiltonian path from $y$ to $b$. The reflected statement holds with the exceptional odd endpoint at $b$ and the prescribed terminal vertex at $c$.
\end{lemma}
\begin{proof}
The only multiple of $Q_k$ in the interval is $c$. Hence there is an odd prime $p<k$ not dividing $y-1$. Put $w=y+p-2$. Then $w$ is odd, $w<c-2$, and $[w,c-1]$ has even order at least $k$. Neither endpoint is divisible by $Q_k$, so the special cycle established in the proof of Theorem~12 of Bani Mostafa--Ghorbani~\cite{BaniMostafaGhorbani2021} gives a Hamiltonian cycle of this interval containing both edges $\{w,w+1\}$ and $\{c-2,c-1\}$. Insert $c$ in the latter edge. Both new edges are coprime, since $c$ is odd and their differences are one and two. The resulting odd-order cycle still contains $\{w,w+1\}$.

Traverse $y,y+1,\ldots,w-1$, then open the new cycle at $\{w,w+1\}$ and traverse it from $w$ to $w+1$. Join to $y-1$ with a coprime jump of difference $p$ and finish consecutively down to $b$. All labels occur once. Signed reflection proves the reflected assertion.
\end{proof}

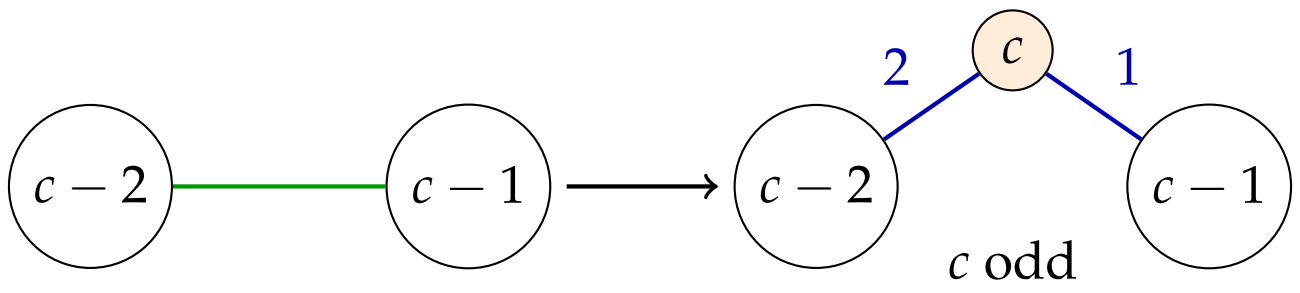
\begin{figure}[htbp]
\centering
\begin{tikzpicture}[font=\small,dot/.style={circle,draw,fill=white,inner sep=3pt}]
\node[dot] (a) at (0,0) {$c-2$};
\node[dot] (b) at (2.5,0) {$c-1$};
\draw[thick,green!60!black] (a)--(b);
\draw[->,thick] (3.15,0)--(4.15,0);
\node[dot] (d) at (4.8,0) {$c-2$};
\node[dot,fill=orange!15] (z) at (6.1,.9) {$c$};
\node[dot] (e) at (7.4,0) {$c-1$};
\draw[thick,blue!70!black] (d)--node[above left] {$2$}(z)--node[above right] {$1$}(e);
\node[below] at (6.1,-.22) {$c$ odd};
\end{tikzpicture}
\caption[Insertion of an exceptional odd label into a special cycle]{The far exceptional endpoint $c$ is inserted into the last boundary edge of the special even cycle. The two new edges have differences two and one, and the near boundary edge used to open the cycle is unchanged.}
\label{fig:odd-far-exception}
\end{figure}

\subsection{Cores incorporating a short leaf path}
Take $r\ge1$ as the designated short arm and $s\ge1$ as the other arm. For distinct roots use $A_{D+L,D;r,s}$, with $D,L$ the two arc lengths. For a positive stem use $F_{L,D;r,s}$ with $D\ge1$ the stem and $L$ the cycle length. For a common root use $F_{L,0;r,s}$, setting $D=0$. Put
\[
 h=\min(D,L,s)\quad(D>0),\qquad h=\min(L,s)\quad(D=0),
 \qquad T=\max(D,L,r,s).
\]
The new construction is for $r\le h/3$.

For the first two forms, denote the two ends of the path of length $D$ by $p_0,p_1$, those of the path of length $L$ by $q_0,q_1$, and the remaining long arm incidence by $a_0$. At the short-arm root the ordered list of incidences other than that arm is $U=(p_0,q_0)$ for distinct roots and $U=(p_0,a_0)$ for a positive stem. At the other root the ordered list is $V=(p_1,q_1,a_0)$ for distinct roots or $V=(p_1,q_0,q_1)$ for a positive stem. Reserve a length $u$ on one incidence of $U$, and lengths $v,f$ on two distinct incidences of $V$ in the chosen order. Each reserve has twelve possible values of prescribed parity in $[8,31]$. The first core is a path of order $r+u+1$, from the short leaf through its root to the tip of the reserved stub; the second core is a path of order $v+f+1$ from the first to the second reserved stub tip. Label both cores consecutively in their specified directions. Write $w(x)$ for the length reserved on incidence $x$ (zero if unreserved). The unit orders, in codes $0,1,2,3,4$, are
\[
 (r+u+1,\ v+f+1,\ D-1-w(p_0)-w(p_1),\
 L-1-w(q_0)-w(q_1),\ s-w(a_0)).
\]
Units 0 and 1 are cores, 2 and 3 are pairs (the smaller half first), and 4 is a pendant block.

For a common root the list at the short arm is $U=(q_0,q_1,a_0)$. Reserve $u$ on one such incidence; the first core runs from the short leaf through the common root to that reserved tip. At the long-arm leaf reserve $v$ edges toward the root. The auxiliary core of order $v+1$ is labeled consecutively from that leaf to the inner tip, whose incidence is denoted $a_1$. The unit orders, in codes $0,1,2,3$, are
\[
 (r+u+1,\ v+1,\ L-1-w(q_0)-w(q_1),\ s-1-v-w(a_0)).
\]
Units 2 and 3 are pairs, the latter joining the main core to the auxiliary tip. No pendant block remains outside the two cores and paired units.

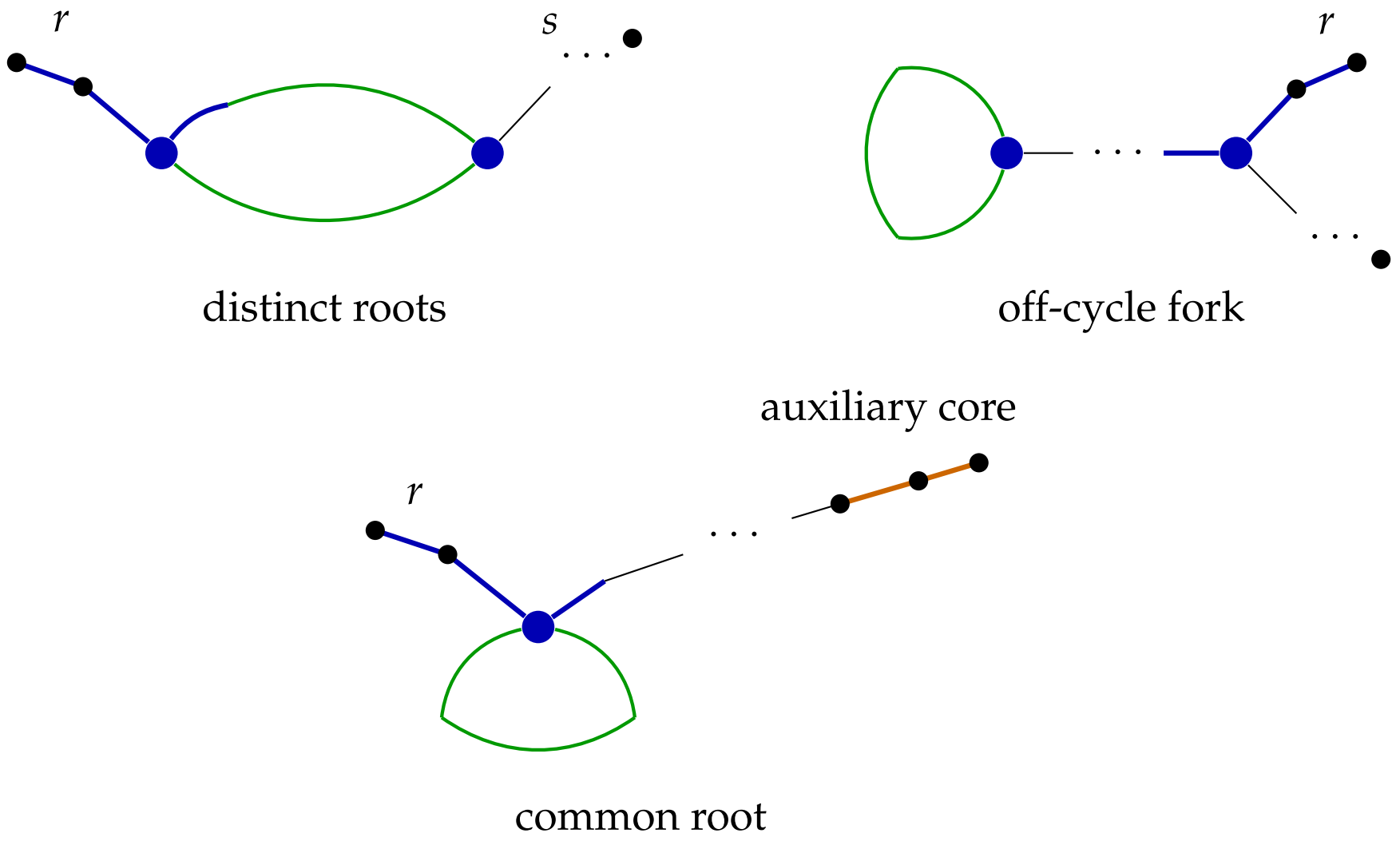
\begin{figure}[htbp]
\centering
\begin{tikzpicture}[font=\small,dot/.style={circle,fill=black,inner sep=1.6pt},root/.style={circle,fill=blue!70!black,inner sep=2.7pt}]
\begin{scope}
\node[root] (x) at (0,0) {};\node[root] (y) at (2.7,0) {};
\draw[blue!70!black,very thick] (x) to[bend left=20] (.55,.4);
\draw[green!60!black,thick] (.55,.4) to[bend left=30] (y);
\draw[green!60!black,thick] (x) to[bend right=40] (y);
\draw[blue!70!black,very thick] (x)--(-.65,.55)--(-1.2,.75);
\node[dot] at (-.65,.55) {};\node[dot] at (-1.2,.75) {};
\draw (y)--(3.22,.55);\node at (3.55,.8) {$\cdots$};\node[dot] at (3.9,.95) {};
\node[above] at (-.83,.87) {$r$};\node[above] at (3.22,.85) {$s$};
\node[below] at (1.35,-1) {distinct roots};
\end{scope}
\begin{scope}[xshift=7cm]
\node[root] (x) at (0,0) {};\node[root] (y) at (1.9,0) {};
\draw[green!60!black,thick] (x) to[bend right=40] (-.9,.7);
\draw[green!60!black,thick] (-.9,.7) to[bend right=40] (-.9,-.7);
\draw[green!60!black,thick] (-.9,-.7) to[bend right=40] (x);
\draw (x)--(.55,0);\node at (.95,0) {$\cdots$};
\draw[blue!70!black,very thick] (1.3,0)--(y);
\draw[blue!70!black,very thick] (y)--(2.4,.53)--(2.9,.75);
\node[dot] at (2.4,.53) {};\node[dot] at (2.9,.75) {};
\draw (y)--(2.4,-.5);\node at (2.75,-.7) {$\cdots$};\node[dot] at (3.1,-.88) {};
\node[above] at (2.65,.85) {$r$};\node[below] at (.95,-1) {off-cycle fork};
\end{scope}
\end{tikzpicture}

\vspace{5pt}
\begin{tikzpicture}[font=\small,dot/.style={circle,fill=black,inner sep=1.6pt},root/.style={circle,fill=blue!70!black,inner sep=2.7pt}]
\node[root] (x) at (0,0) {};
\draw[green!60!black,thick] (x) to[bend right=35] (-.8,-.75);
\draw[green!60!black,thick] (-.8,-.75) to[bend right=35] (.8,-.75);
\draw[green!60!black,thick] (.8,-.75) to[bend right=35] (x);
\draw[blue!70!black,very thick] (x)--(-.75,.6)--(-1.35,.8);
\node[dot] at (-.75,.6) {};\node[dot] at (-1.35,.8) {};
\draw[blue!70!black,very thick] (x)--(.55,.38);
\draw (.55,.38)--(1.2,.6);\node at (1.65,.76) {$\cdots$};\draw (2.1,.9)--(2.5,1.02);
\draw[orange!80!black,very thick] (2.5,1.02)--(3.15,1.21)--(3.65,1.36);
\node[dot] at (2.5,1.02) {};\node[dot] at (3.15,1.21) {};\node[dot] at (3.65,1.36) {};
\node[above] at (-1.02,.88) {$r$};\node[above] at (2.9,1.48) {auxiliary core};
\node[below] at (.85,-1.33) {common root};
\end{tikzpicture}
\caption[Path cores absorbing a short arm]{The short arm is absorbed into a blue core together with one long-path stub. At a common root the orange core at the second leaf supplies a separate attachment for completing the long arm as a pair. In the two-root forms the second branching vertex has its own bounded core (not highlighted). Drawings are schematic.}
\label{fig:short-arm-cores}
\end{figure}

\subsection{Selection and completion}
Fix the incidence choices, unit order, reserve parities, core directions and assignments of paired halves to incidences. Adding the unit orders locates their intervals; the main core with lower label $B$ has distinguished positions at offsets $0,r,r+u$ and the second branching core at $0,v,v+f$. Reflection exchanges offsets $i$ and $n-1-i$. The short leaf has no external attachment. In the auxiliary core the tip is at offset $v$ before reflection. At an interior branching vertex all unreserved incidences have that vertex's label.

The required layout conditions for every input parity and exceptional outer endpoint designation are:
\begin{enumerate}
\item Every proper unit-boundary position and every ordinary attachment label is a nonconstant affine function of reserves. A core may occupy a full outer endpoint only if its outer label has no attachment, or in the exceptional tip case below.
\item A paired half with an even far endpoint has an odd attaching root. An odd-length even-start pendant block, or an even-length pendant block with an exceptional odd outer endpoint, has an odd root.
\item If $z$ is a full outer endpoint, its unit is a pendant block, a core with no attachment at that endpoint, or one of two exceptions: an odd exterior core tip attached to the numerically adjacent half of a pair with odd far endpoint, or an odd far endpoint of a pair whose attaching root is odd. The first exception uses a dyadic jump, and the second uses Lemma~\ref{lem:directed-odd-exception}.
\end{enumerate}
The attached exterior core tip must actually carry $z$; an ordinary nonexceptional attachment is always subject to the affine nonconstancy condition.

\begin{lemma}[Short-arm completion]\label{lem:short-arm-completion}
Suppose $r\le h/3$, $h\ge30000$ and $T\le10h$. If the described layouts exist for every interval of order $N=D+L+r+s$, then the graph is uniformly prime. The same holds for sufficiently large $T$ with $r\le h/3$ and $h\ge C_8T^{0.525}$, for a sufficiently large absolute constant $C_8$.
\end{lemma}
\begin{proof}
Every reserve contributes with sign $+1$ to one core unit and $-1$ to one other unit. Each unit boundary varies by at most $66=3\cdot22$, and so does a paired-half boundary (the rounded average of the two unit boundaries). A specified attachment label is the lower label of its core plus a constant and a sum of a subset of reserves. Its reserve coefficients also belong to $\{-1,0,1\}$, so its variation is at most $66$, independently of $r$.

Each noncore block has order at least $h/2-32$, since a pair loses at most $63$ vertices before halving. The fixed-tuple root-specific central jump window has length at least $h/2-33-4k$; its endpoints vary by at most $132$ each. After intersection and raising the lower endpoint to $3300$, the length is at least
\[
 h/2-3597-4k.
\]
Choose $k$ by Lemma~\ref{lem:strong-primorial-k}. In the explicit regime $N\le31h$ and $k\le K(h)=\max(100,2\log(62h)+2)$. At $h=30000$ the bound equals $11003$, and the ratios $3597/h$ and $K(h)/h$ decrease thereafter. Thus the window exceeds $h/5$ and the prime quartets of Lemma~\ref{lem:merged-root-windows} exist by the same relative-gap estimates. Under the asymptotic condition $k=O(\log T)$ and the windows likewise exceed $h/5$ eventually. Baker--Harman--Pintz~\cite{BakerHarmanPintz2001} supplies the four primes in each window on increasing $C_8$.

There is at most one weak label per ordinary attachment (divisible by three or more primes in its quartet), since two such labels share a prime exceeding the possible difference $66$. Exclude that value, and exclude $z$ at every proper unit boundary's two flanking labels (only one equality is possible by parity). Every interior branching label must avoid $z$ as well. The two-root cases have at most five ordinary attachments, four proper boundaries and two interior branching vertices, yielding at most eleven forbidden affine equalities; the common-root case has at most four, three and one respectively, giving at most eight. The exceptional exterior tip is exempt. Each equality is nonconstant and excludes at most one twelfth of the tuples. Hence some reserve tuple meets all exclusions, even if $r=1$.

Label both cores consecutively. At least two primes in each ordinary quartet give coprime jumps, and for paired blocks one of them avoids $z$ at the required neighbor of its landing. With a nonexceptional far endpoint use Lemma~\ref{lem:directed-central-path}; in the permitted odd exceptional far-endpoint case the odd root jumps to an even central label, and Lemma~\ref{lem:directed-odd-exception} applies. For an exceptional exterior tip the core order is at most $n\le h/3+63$ and the adjacent half has order $J\ge h/2-32$. The inequality $J\ge n+6k+1$ follows from $h/6\ge96+6K(h)$, true at $30000$ and thereafter, or eventually in the asymptotic regime. Thus $[n+2k,n+J-1-2k]$ contains a power of two giving a coprime jump to an odd central label. The far endpoint is odd and nonexceptional, so the directed lemma applies. Join the consecutive inner endpoints of each pair. Complete any pendant block as in Theorem~\ref{thm:unified-core-completion}. The cores and completed blocks partition the interval and realize exactly the given graph.
\end{proof}

\subsection{Parity certificates}
Tables~\ref{tab:short-arm-A}--\ref{tab:short-arm-C} specify all admissible input parities and exception designations. Each cell consists of
\[
 \text{stub indices}\mid\text{unit order}\mid\text{reserve bits}\mid
 \text{core directions}\mid\text{pair assignments}.
\]
For the two-root forms the stub indices select one incidence of $U$ and two distinct incidences of $V$ in order (zero-based). The reserve bits are $u,v,f$. A direction bit zero labels increasingly in the order specified above and one decreasingly. The pair-assignment bits refer to units 2 and 3: zero assigns indices 0 and 1 to the first and second halves, one exchanges them.

For the common-root form the stub index selects one incidence of $U$, reserve bits are $u,v$, and the second direction bit refers to the auxiliary core from leaf to tip. Pair assignments refer to $(q_0,q_1)$ and $(a_0,a_1)$, respectively. The input bits are $(D,L,r,s,a)$ for the two-root forms or $(L,r,s,a)$ for common roots; the columns are the three possible outer-exception designations. The checks are direct parity and affine-coefficient tests using the displayed orders and core positions. Varying one reserve at a time tests nonconstancy. The common-root table includes two cases with an exceptional odd far endpoint of a paired block.

\begin{table}[htbp]
\centering\scriptsize\setlength{\tabcolsep}{4pt}
\begin{tabular}{c|lll}
\toprule
Input & No outer exception & Left exception & Right exception\\
\midrule
00000 & 001 20143 001 01 00 & 002 40132 010 00 10 & 002 20134 001 01 00\\
00001 & 001 20143 001 01 00 & 002 40132 010 00 10 & 002 20134 001 01 00\\
00010 & 001 20143 001 01 01 & 002 40132 010 00 10 & 002 20134 001 01 00\\
00011 & 001 20143 000 01 00 & 001 02143 100 11 00 & 001 20431 010 00 10\\
00100 & 001 20143 000 11 00 & 002 40132 010 00 10 & 002 20134 000 11 00\\
00101 & 001 20143 000 01 00 & 001 02143 000 11 00 & 001 20431 001 00 00\\
00110 & 001 20143 000 11 00 & 002 40132 000 10 00 & 001 20431 010 00 00\\
00111 & 001 20143 001 01 01 & 001 02143 001 11 01 & 002 20134 001 01 00\\
01010 & 001 20143 001 01 00 & 002 40132 001 00 00 & 001 24031 010 00 00\\
01011 & 001 20143 000 01 00 & 001 02143 100 11 00 & 002 20134 000 01 01\\
01100 & 001 20143 000 11 00 & 002 40132 000 00 01 & 001 20431 010 00 00\\
01101 & 001 20143 000 01 01 & 001 02143 000 11 01 & 002 20134 000 01 01\\
01110 & 001 20143 000 11 00 & 002 40132 000 10 00 & 002 20134 000 11 00\\
01111 & 001 20143 000 01 00 & 001 02143 000 11 00 & 001 20431 010 10 10\\
10010 & 001 20143 000 01 10 & 002 40132 001 00 10 & 001 20431 110 00 00\\
10011 & 001 20143 001 01 01 & 001 12043 001 00 11 & 002 20134 001 01 00\\
10100 & 001 20143 000 01 00 & 002 40132 000 00 00 & 001 20431 001 00 00\\
10101 & 001 20143 000 11 00 & 001 02143 000 11 00 & 002 20134 000 11 00\\
10110 & 001 20143 001 01 01 & 002 40132 000 10 00 & 002 20134 001 01 00\\
10111 & 001 20143 000 01 00 & 001 02143 000 11 00 & 001 20431 001 10 10\\
11000 & 001 20143 000 01 11 & 002 40132 000 00 11 & 002 20134 000 01 11\\
11001 & 001 20143 000 01 11 & 002 40132 001 00 00 & 002 20134 000 01 11\\
11010 & 001 20143 000 01 10 & 002 40132 001 00 00 & 002 20134 000 01 11\\
11011 & 001 20143 000 01 10 & 001 02143 101 11 00 & 001 24031 010 00 00\\
11100 & 001 20143 000 01 01 & 002 40132 000 00 11 & 002 20134 000 01 01\\
11101 & 001 20143 000 01 01 & 001 02143 000 11 00 & 001 20431 001 10 10\\
11110 & 001 20143 000 01 00 & 002 40132 000 00 11 & 001 31420 010 00 10\\
11111 & 001 20143 000 01 00 & 001 02143 000 11 00 & 002 20134 000 01 01\\
\bottomrule\end{tabular}
\caption{Short-arm layouts for distinct cycle roots. Input bits are $(D,L,r,s,a)$.}
\label{tab:short-arm-A}
\end{table}

\begin{table}[htbp]
\centering\scriptsize\setlength{\tabcolsep}{4pt}
\begin{tabular}{c|lll}
\toprule
Input & No outer exception & Left exception & Right exception\\
\midrule
00000 & 001 20143 001 01 01 & 101 41023 001 00 00 & 001 30421 001 01 01\\
00001 & 001 20143 000 01 00 & 001 02143 100 11 00 & 101 20134 000 00 00\\
00010 & 001 20143 001 01 00 & 101 41023 001 00 00 & 101 20134 001 01 01\\
00011 & 001 20143 001 01 00 & 001 02143 111 11 01 & 001 20431 010 00 11\\
00100 & 001 20143 000 11 00 & 101 41023 001 01 00 & 101 20134 000 10 00\\
00101 & 001 20143 000 01 00 & 001 02143 000 11 00 & 001 20431 010 10 11\\
00110 & 001 20143 000 11 00 & 101 41023 000 00 00 & 001 20431 010 00 01\\
00111 & 001 20143 001 01 00 & 001 02143 001 11 00 & 101 20134 000 00 00\\
01010 & 001 20143 001 01 00 & 101 41023 001 00 00 & 001 24031 010 00 01\\
01011 & 001 20143 100 01 00 & 001 13042 010 01 10 & 101 20134 010 00 10\\
01100 & 001 20143 000 11 00 & 101 41023 001 01 00 & 001 20431 010 00 01\\
01101 & 001 20143 010 11 10 & 001 13042 010 11 10 & 101 20134 010 11 10\\
01110 & 001 20143 000 11 00 & 101 41023 000 00 00 & 101 20134 000 10 00\\
01111 & 001 20143 001 01 00 & 001 02143 001 11 00 & 001 20431 001 00 01\\
10000 & 001 20143 000 01 10 & 101 41023 001 01 00 & 101 20134 000 00 10\\
10001 & 001 20143 000 01 10 & 001 02143 100 11 00 & 001 20431 010 00 01\\
10010 & 001 20143 010 01 00 & 101 41023 001 00 01 & 001 30421 101 11 01\\
10011 & 001 20143 001 01 00 & 001 12043 001 00 10 & 101 20134 000 00 10\\
10100 & 001 20143 000 01 00 & 101 41023 000 10 10 & 001 30421 001 01 01\\
10101 & 001 20143 000 01 00 & 001 02143 000 11 00 & 101 20134 000 00 00\\
10110 & 001 20143 001 01 00 & 101 41023 000 00 00 & 101 20134 000 00 00\\
10111 & 001 20143 000 11 00 & 001 02143 000 11 00 & 001 20431 010 00 01\\
11000 & 001 20143 000 01 10 & 101 41023 001 01 00 & 001 20431 110 00 01\\
11001 & 001 20143 010 01 00 & 001 13042 110 11 10 & 101 20134 010 01 00\\
11110 & 001 20143 001 01 00 & 101 41023 000 00 00 & 001 20431 001 00 01\\
11111 & 001 20143 000 11 00 & 001 02143 000 11 00 & 101 20134 000 10 00\\
\bottomrule\end{tabular}
\caption{Short-arm layouts for positive stems. Input bits are $(D,L,r,s,a)$.}
\label{tab:short-arm-F}
\end{table}

\begin{table}[htbp]
\centering\scriptsize\setlength{\tabcolsep}{4pt}
\begin{tabular}{c|lll}
\toprule
Input & No outer exception & Left exception & Right exception\\
\midrule
0000 & 0 1023 00 00 00 & 0 1023 00 00 00 & 0 2301 01 01 01\\
0001 & 0 1023 01 00 01 & 0 1023 01 00 01 & 0 2301 01 01 01\\
0010 & 0 1023 00 00 01 & 0 1023 00 00 01 & 0 2301 00 01 01\\
0011 & 0 1023 00 00 01 & 0 1023 00 00 01 & 0 2301 00 01 01\\
0100 & 0 1023 01 00 00 & 0 1023 01 00 00 & 0 2301 00 01 00\\
0101 & 0 1023 00 00 00 & 0 1023 00 00 00 & 0 2301 00 11 00\\
0110 & 0 1023 00 10 00 & 0 1023 00 10 00 & 0 2301 00 11 00\\
0111 & 0 1023 00 00 00 & 0 1023 00 00 00 & 0 2301 00 01 00\\
1010 & 0 1023 00 00 00 & 0 1023 00 00 00 & 0 1032 00 00 00\\
1011 & 0 2103 01 01 00 & 0 2103 01 01 00 & 0 2301 00 01 01\\
1100 & 0 1023 00 10 00 & 0 1023 00 10 00 & 0 2301 00 11 00\\
1101 & 0 1023 00 00 00 & 0 1023 00 00 00 & 0 2301 00 01 00\\
1110 & 0 1023 00 10 01 & 0 1023 00 10 01 & 0 2301 00 01 00\\
1111 & 0 1023 00 00 00 & 0 1023 00 00 00 & 0 2301 00 11 00\\
\bottomrule\end{tabular}
\caption{Short-arm layouts for common roots, with an auxiliary core at the long-arm leaf. Input bits are $(L,r,s,a)$.}
\label{tab:short-arm-C}
\end{table}

\begin{theorem}[Classification with one possibly short arm]\label{thm:short-arm-classification}
For every connected two-leaf unicyclic graph let $r$ be one pendant length, let $h$ be the minimum of all remaining positive structural lengths, and let $T$ be the maximum of all structural lengths. If $h\ge30000$ and $T\le10h$, then
\[
 \boxed{G\text{ is uniformly prime}\quad\Longleftrightarrow\quad
 \alpha(G)\ge\lceil |V(G)|/2\rceil.}
\]
For sufficiently large $T$ the same holds whenever $h\ge C_9T^{0.525}$ for some absolute constant $C_9$, without a ratio restriction. No lower bound beyond positivity is imposed on $r$.
\end{theorem}
\begin{proof}
Necessity is Theorem~\ref{uni:thm:alpha}. For $r\le h/3$ the three tables verify the layout conditions of Lemma~\ref{lem:short-arm-completion} for all admissible parities. The $84+78+42=204$ cells, affine conditions, and numerical jumps are independently checked by \texttt{verify\_short\_arm.py}. The lemma proves sufficiency. For $r\ge h$ apply the original comparable theorem. For $h/3\le r\le h$ use Lemma~\ref{lem:sharper-bounded-windows} with $b=r$ and the proof of Theorem~\ref{thm:three-long-paths}: $N\le31h$ and the pre-truncation window length is at least $h/6-371-4K(h)$, with identical dyadic half-length bounds. Thus all connections can be completed. Under the asymptotic condition with $r\ge h/3$ the minimum structural length is at least $h/3$ and Theorem~\ref{thm:all-two-leaf-comparable} applies on increasing $C_9$.
\end{proof}

\subsection{Combining regimes: a finite global reduction}
Write $\beta=0.525$.

\begin{theorem}[Asymptotic classification of common-root two-leaf graphs]\label{thm:common-root-global-asymptotic}
There is an absolute integer $N_0$ such that every common-root graph $F_{m,0;r,s}$ of order $N\ge N_0$ is uniformly prime if and only if
\[
 \alpha(F_{m,0;r,s})\ge\lceil N/2\rceil,
 \qquad\text{equivalently, }m\text{ is even or at least one of }r,s\text{ is odd}.
\]
Thus the independence criterion for this form is equivalent to finitely many graph instances, with a bound independent of all three lengths.
\end{theorem}
\begin{proof}
Order $r\le s$ and put $T=\max(m,r,s)$. Choose an absolute constant $K\ge\max(2C_5,C_9)$. Call a length short if it is less than $KT^\beta$. All subsequent assertions are for sufficiently large $T$. If none is short, Theorem~\ref{thm:all-two-leaf-comparable} applies. If just one arm is short, Theorem~\ref{thm:short-arm-classification} applies to the other two lengths.

If just the cycle is short and $m\ge(K/2)T^\beta$, all three lengths are at least $C_5T^\beta$ and the all-long theorem applies. Otherwise $r,s\ge KT^\beta>2m$. When $m$ is large, $2m\ge m+C m^\beta$; for the bounded remaining $m$ the growing lower bound on the arms suffices. Thus Theorem~\ref{thm:balanced-two-leaf}, with cycle--stem size $m$, applies in either case.

If at least two lengths are short, the maximum $T$ is not short. If $s=T$, then $m+r=O(T^\beta)$, so $s\ge\max(1000,64(m+r+1))$ for large $T$, and Theorem~\ref{thm:all-longer-arm} applies. If $m=T$, then $M=r+s+1=O(T^\beta)$ and $m-1\ge3\cdot10^5 M(\log(2M))^2$ for large $T$, so Corollary~\ref{cor:long-cycle-common-root} applies. These cases exhaust the parameters. Since $N\le3T$, some absolute $N_0$ suffices. Necessity and the parity equivalence follow from Proposition~\ref{prop:two-leaf-alpha}.
\end{proof}
No numerical value of $N_0$ is asserted. This global reduction is distinct from the fixed cycle--stem size reductions proved previously.

\begin{corollary}[Two short paths in the distinct-root obstruction]\label{cor:distinct-two-short}
For some absolute $K'>0$, every distinct-root counterexample $A_{m,d;r,s}$ to the independence criterion with sufficiently large
\[
 T=\max(d,m-d,r,s),\qquad d\le m-d,\quad r\le s
\]
satisfies
\[
 d<K'T^{0.525},\quad r<K'T^{0.525},\quad
 m-d\ge K'T^{0.525},\quad s\ge K'T^{0.525}.
\]
\end{corollary}
\begin{proof}
Choose $K'\ge\max(C_7,C_9)$. If both arms are short (less than $K'T^\beta$), then $m\ge T$ for large $T$ and $r+s=O(T^\beta)$, so Theorem~\ref{thm:large-cycle-all-distances} applies. If both arcs are short, $m=O(T^\beta)$ and $s=T$ for large $T$. Either the balanced-arm bound applies or $r<m+C m^\beta=O(T^\beta)$, so the longer-arm theorem applies. Thus neither both arms nor both arcs can be short in a counterexample. If the shorter arc is not short, both arcs and the larger arm meet the threshold and Theorem~\ref{thm:short-arm-classification} applies. If the shorter arm is not short, both arms and the larger arc meet the threshold and Theorem~\ref{thm:three-long-paths} applies. Therefore precisely the short arc and short arm must be short.
\end{proof}
The remaining distinct-root regime has one short arc and one short arm simultaneously. For a positive-stem fork a short cycle remains a possible single short structural path; the other cases must involve at least two short paths.

\section{Double absorption and a global distinct-root reduction}\label{nav:sec:double-absorption}
The short-connector theorem and the short-arm theorem leave a regime in which both a connecting path and a pendant arm are short. We now absorb both into one path core, using an auxiliary core at the other leaf. This closes the asymptotic classification of distinct-root graphs. For positive-stem forks a further cycle-plus-stub core treats a short cycle, even when one arm is also short.

\subsection{A short connector together with a short arm}
Consider
\[
 A_{d+L,d;r,s}\quad\text{or}\quad F_{L,d;r,s}\ (d\ge1).
\]
In the first graph the short connector is the $d$-edge arc, and in the second it is the stem. Let
\[
 h=\min(L,s),\qquad T=\max(d,L,r,s),\qquad N=d+L+r+s.
\]
The new layouts are used when $d+r\le h/3$. They consist of a main core from the short-arm leaf, along the short arm and connector, and then along a reserved stub of length $u$; an auxiliary core from the long-arm leaf, of $v$ reserved edges; and two paired units completing the length-$L$ path and the length-$s$ arm.

Denote the long cycle or arc incidences by $c_0,c_1$, and the two ends of the unreserved long arm by $a_0,a_1$, with $a_1$ at the auxiliary tip. For distinct roots $c_0$ is at the root of the short arm and the two choices for the last stub of the main core are $(c_1,a_0)$; for a fork $a_0$ is at the root of the short arm and the two choices are $(c_1,c_0)$ at the cycle root. If $w(x)$ is the reserved length at incidence $x$ (zero if not reserved), the four unit orders are
\[
 (d+r+u+1,\ v+1,\ L-1-w(c_0)-w(c_1),\
 s-1-w(a_0)-v).
\]
Units 0 and 1 are cores and units 2 and 3 are the paired units. The four attachments are at the two main branching vertices, the main reserved tip, and the auxiliary reserved tip. A core may be reflected in its own interval.

\begin{figure}[htbp]
\centering
\begin{tikzpicture}[font=\small,dot/.style={circle,fill=black,inner sep=1.6pt},root/.style={circle,fill=blue!70!black,inner sep=2.7pt}]
\node[root] (x) at (0,0) {};\node[root] (y) at (2.8,0) {};
\draw[blue!70!black,very thick] (x)--(.65,0);\node at (1.4,0) {$\cdots$};\draw[blue!70!black,very thick] (2.15,0)--(y);
\draw[green!60!black,thick] (x) to[bend left=42] (y);
\draw[blue!70!black,very thick] (x)--(-.65,-.55)--(-1.15,-.78);
\node[dot] at (-.65,-.55) {};\node[dot] at (-1.15,-.78) {};
\draw[blue!70!black,very thick] (y)--(3.4,-.45); \draw (3.4,-.45)--(4,-.55);
\node at (4.5,-.62) {$\cdots$};\draw (5,-.7)--(5.45,-.77);
\draw[orange!80!black,very thick] (5.45,-.77)--(6.1,-.88)--(6.7,-.98);
\node[dot] at (5.45,-.77) {};\node[dot] at (6.1,-.88) {};\node[dot] at (6.7,-.98) {};
\node[above] at (1.4,1.08) {$L$};\node[below] at (1.4,-.15) {$d$};
\node[above left] at (-.6,-.36) {$r$};
\node[above] at (4.6,-.38) {$s$};\node[below] at (5.95,-1.05) {auxiliary core};
\end{tikzpicture}
\caption[Double absorption for distinct roots]{The blue core absorbs both short paths, the arm $r$ and arc $d$, together with one reserved stub. The orange core lies at the long-arm leaf. The long arc and unreserved part of the long arm are completed in paired blocks. For a positive-stem fork the blue connector is the stem and the long arc is replaced by a cycle based at the second root.}
\label{fig:double-short-core}
\end{figure}
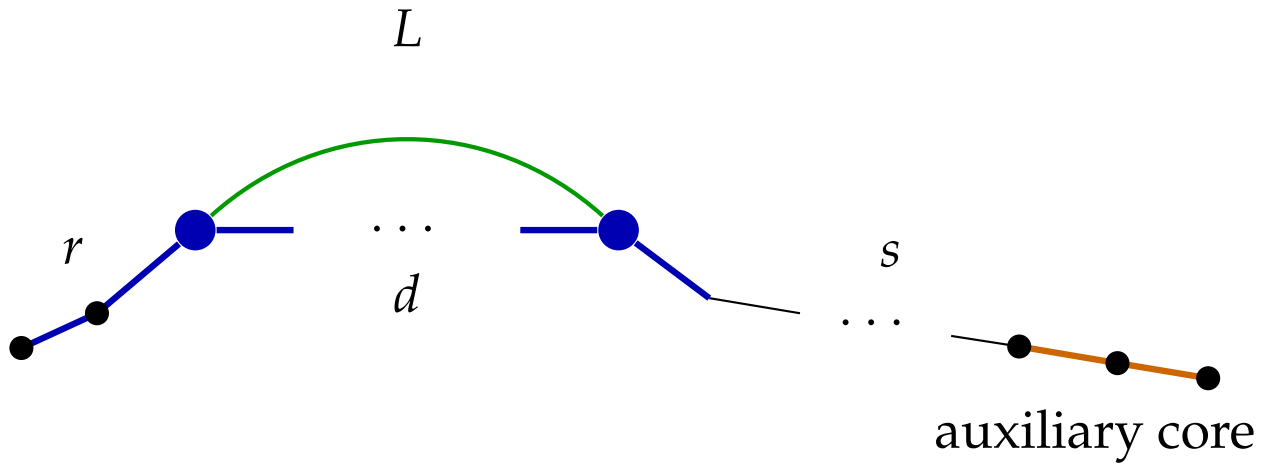

There are two modes for the main core. In mode 0 use consecutive labels and ten choices for each reserve of the specified parity in $[8,27]$. In mode 1 use the same choices for $v$, but take $u\in\{2^j-1:1\le j\le10\}$. If the main core interval starts at $B$ and ends at $C$, the first $r+d$ vertices use $B,\ldots,B+r+d-1$ and the last $u+1$ use $C,C-1,\ldots,B+r+d$. The jump has dyadic difference $u+1$ and both joining labels must be odd in the chosen labeling, after reflection if used. The three attachment labels of the main core, before reflection and in the order encountered along its path, are
\[
 (B+r,B+r+d,C)\ \text{in mode 0},\qquad
 (B+r,C,B+r+d)\ \text{in mode 1}.
\]
The short leaf is not an attachment; the auxiliary attachment is its core tip.

The layouts satisfy the conditions of Section~\ref{nav:sec:short-arm}: proper boundaries and ordinary attachment labels are nonconstant affine functions, the even far endpoint of a paired half requires an odd root, and the only permitted exterior attached core label is the odd exceptional label $z$, matched to the adjacent half with odd far endpoint. A paired far endpoint may carry $z$ only when it and its root are odd, allowing Lemma~\ref{lem:directed-odd-exception}. A full outer leaf label needs no external attachment. In mode 1 the possible exterior exceptional numerical attachment need not be a graph-theoretic tip, but the arithmetic dyadic jump from the extreme label is unchanged.

Tables~\ref{tab:double-A} and~\ref{tab:double-F} give all layouts. A cell consists of five groups: the mode and stub-choice bits, the four-digit unit order, the two reserve parity bits, the two core-direction bits, and the two pair-assignment bits. A direction bit one reflects that core; assignment bit one reverses the order of the two incidences in the corresponding pair $(c_0,c_1)$ or $(a_0,a_1)$. Input bits are $(d,L,r,s,a)$ and columns have the same outer-exception meanings as the earlier tables. The parity and nonzero affine slopes are checked directly from the orders and the three main-core labels above. In mode 1 check the two joining labels as well. These tables have $84$ and $78$ cells, with mode 1 occurring only in three distinct-root cells.

\begin{table}[htbp]
\centering\scriptsize\setlength{\tabcolsep}{4pt}
\begin{tabular}{c|lll}
\toprule
Input & No outer exception & Left exception & Right exception\\
\midrule
00000 & 00 1023 00 00 00 & 00 1023 00 00 00 & 00 1023 00 00 01\\
00001 & 00 1023 01 00 01 & 00 1023 01 00 01 & 00 2301 01 01 01\\
00010 & 00 1023 00 00 01 & 00 1023 00 00 01 & 00 2301 00 01 01\\
00011 & 00 1023 00 00 01 & 00 1023 00 00 01 & 00 1023 01 00 01\\
00100 & 00 1023 01 00 00 & 00 1023 01 00 00 & 00 2301 00 01 00\\
00101 & 00 1023 00 00 00 & 00 1023 00 00 00 & 00 1023 00 00 00\\
00110 & 00 1023 00 10 00 & 00 1023 00 10 00 & 00 1023 01 00 00\\
00111 & 00 1023 00 00 00 & 00 1023 00 00 00 & 00 2301 00 01 00\\
01010 & 00 1023 00 00 00 & 00 1023 00 00 00 & 00 1032 00 00 00\\
01011 & 00 2103 01 01 00 & 00 2103 01 01 00 & 00 2301 00 01 01\\
01100 & 00 1023 00 10 00 & 00 1023 00 10 00 & 00 1023 00 10 01\\
01101 & 00 1023 00 00 00 & 00 1023 00 00 00 & 00 2301 00 01 00\\
01110 & 00 1023 00 10 01 & 00 1023 00 10 01 & 00 2301 00 01 00\\
01111 & 00 1023 00 00 00 & 00 1023 00 00 00 & 00 1023 00 00 00\\
10010 & 00 1023 00 10 00 & 00 1023 00 10 00 & 00 1032 00 10 01\\
10011 & 00 2103 00 10 01 & 00 2103 00 10 11 & 00 2301 00 01 00\\
10100 & 00 1023 01 00 01 & 00 1023 01 00 01 & 00 1032 01 00 10\\
10101 & 00 2103 01 00 00 & 00 2103 01 00 00 & 00 2301 01 01 01\\
10110 & 10 1023 10 10 11 & 10 1023 10 10 11 & 10 2301 10 01 00\\
10111 & 00 1023 00 00 01 & 00 1023 00 00 01 & 00 1032 00 00 10\\
11000 & 00 1023 00 00 10 & 00 1023 00 00 10 & 00 1023 00 10 01\\
11001 & 00 1023 00 00 10 & 00 1023 00 00 10 & 00 2301 00 01 00\\
11010 & 00 1023 00 10 01 & 00 1023 00 10 01 & 00 2301 00 01 10\\
11011 & 00 1023 00 00 10 & 00 1023 00 00 10 & 00 1023 00 00 10\\
11100 & 00 1023 01 00 10 & 00 1023 01 00 10 & 00 2301 01 01 01\\
11101 & 00 1023 00 00 10 & 00 1023 00 00 10 & 00 1023 00 00 10\\
11110 & 00 1023 00 00 10 & 00 1023 00 00 10 & 00 1023 01 00 10\\
11111 & 00 1023 00 00 10 & 00 1023 00 00 10 & 00 2301 00 01 01\\
\bottomrule\end{tabular}
\caption{Double-absorption layouts for distinct roots. Input parities: $(d,L,r,s,a)$.}
\label{tab:double-A}
\end{table}

\begin{table}[htbp]
\centering\scriptsize\setlength{\tabcolsep}{4pt}
\begin{tabular}{c|lll}
\toprule
Input & No outer exception & Left exception & Right exception\\
\midrule
00000 & 00 1023 00 00 00 & 00 1023 00 00 00 & 00 1023 00 00 01\\
00001 & 00 1023 01 00 01 & 00 1023 01 00 01 & 00 2301 01 01 01\\
00010 & 00 1023 00 00 01 & 00 1023 00 00 01 & 00 2301 00 01 01\\
00011 & 00 1023 00 00 01 & 00 1023 00 00 01 & 00 1023 01 00 01\\
00100 & 00 1023 01 00 00 & 00 1023 01 00 00 & 00 2301 00 01 00\\
00101 & 00 1023 00 00 00 & 00 1023 00 00 00 & 00 1023 00 00 00\\
00110 & 00 1023 00 10 00 & 00 1023 00 10 00 & 00 1023 01 00 00\\
00111 & 00 1023 00 00 00 & 00 1023 00 00 00 & 00 2301 00 01 00\\
01010 & 00 1023 00 00 00 & 00 1023 00 00 00 & 00 1032 00 00 00\\
01011 & 00 2103 01 01 00 & 00 2103 01 01 00 & 00 2301 00 01 01\\
01100 & 00 1023 00 10 00 & 00 1023 00 10 00 & 00 1023 00 10 01\\
01101 & 00 1023 00 00 00 & 00 1023 00 00 00 & 00 2301 00 01 00\\
01110 & 00 1023 00 10 01 & 00 1023 00 10 01 & 00 2301 00 01 00\\
01111 & 00 1023 00 00 00 & 00 1023 00 00 00 & 00 1023 00 00 00\\
10000 & 00 1023 01 00 00 & 00 1023 01 00 00 & 00 2301 00 01 00\\
10001 & 00 1023 00 00 00 & 00 1023 00 00 00 & 00 1023 00 00 00\\
10010 & 00 1023 00 00 00 & 00 1023 00 00 00 & 00 1023 01 00 00\\
10011 & 00 1023 00 00 00 & 00 1023 00 00 00 & 00 2301 00 11 00\\
10100 & 00 1023 00 00 00 & 00 1023 00 00 00 & 00 1023 01 00 00\\
10101 & 00 1023 00 00 00 & 00 1023 00 00 00 & 00 2301 01 01 00\\
10110 & 00 1023 01 00 00 & 00 1023 01 00 00 & 00 2301 10 01 10\\
10111 & 00 1023 00 00 00 & 00 1023 00 00 00 & 00 1023 00 00 00\\
11000 & 00 1023 00 10 00 & 00 1023 00 10 00 & 00 1032 00 10 00\\
11001 & 00 2103 01 11 00 & 00 2103 01 11 00 & 00 2301 00 01 00\\
11110 & 00 1023 10 10 00 & 00 1023 10 10 00 & 00 1032 10 10 01\\
11111 & 00 2103 10 10 01 & 00 2103 10 10 11 & 00 2301 10 01 00\\
\bottomrule\end{tabular}
\caption{Double-absorption layouts for positive-stem forks. Input parities: $(d,L,r,s,a)$.}
\label{tab:double-F}
\end{table}

\begin{theorem}[Two long paths, with a short connector and arm]\label{thm:double-short}
For either of the two graph forms above, if $d+r\le h/3$, $h\ge30000$, $T\le10h$, then
\[
 \boxed{G\text{ is uniformly prime}\quad\Longleftrightarrow\quad
 \alpha(G)\ge\lceil N/2\rceil.}
\]
Moreover, for sufficiently large $T$ the equivalence holds if $h=\min(L,s)\ge C_{10}T^{0.525}$ for a sufficiently large absolute constant $C_{10}$, with \emph{no} restriction on $d+r$ or the ratio $T/h$.
\end{theorem}
\begin{proof}
First assume $d+r\le h/3$. Necessity is the independence obstruction. For the sufficient direction the root-specific range of each ordinary attachment has diameter at most $1040$, since its affine coefficients are in $\{-1,0,1\}$ and the two reserve variations are at most $1022$ and $18$. The same bound holds at unit boundaries and paired-half boundaries. The paired halves have lengths at least $h/2-526$. Consequently the common jump windows have lengths at least $h/2-7987-4k$, exactly as in Lemma~\ref{lem:merged-root-windows}. Here $N\le21h$ in the explicit regime, so the same prime-gap inequalities supply four primes exceeding $3300$ per ordinary attachment. In the asymptotic regime with $d+r\le h/3$ the same follows by Baker--Harman--Pintz.

Excluding each possible weak value, keeping $z$ off proper boundaries, and excluding $z$ at main attachments that are not numerical extremes gives at most four plus three plus two forbidden affine equalities. The auxiliary attachment is a numerical extreme of its core; the main core has at least one attachment at its numerical extreme in either mode. An exterior exceptional attachment is exempt. Each equality excludes at most one tenth of the reserve tuples, hence all exclusions are avoidable simultaneously. The selected core labelings are coprime, including the possible internal dyadic join.

At least two prime jumps at each ordinary root are coprime; choose one whose directed neighboring label is not $z$. Construct the paired paths by the two directed-path lemmas, including the exceptional odd far-endpoint case if required. If there is an exceptional exterior core attachment, the core order is at most $h/3+1024$ and the adjacent half order is at least $h/2-526$, so $J\ge n+6k+1$ by $h/6\ge1551+6K(h)$ in the explicit regime, or eventually in the asymptotic regime. Here $K(h)=\max(100,2\log(62h)+2)$. The usual dyadic window contains a power of two; its landing and far endpoint are odd, with $z$ in the core. Complete this half by Lemma~\ref{lem:directed-central-path}. Joining the consecutive inner endpoints of both pairs recovers the exact lengths $L,s$, and all labels are used once.

Finally in the ratio-free asymptotic regime, if $d+r>h/3$, either $d\ge h/6$ or $r\ge h/6$. In the first case Theorem~\ref{thm:short-arm-classification} applies, since the minimum of $d,L,s$ is at least $h/6$. In the second case Theorem~\ref{thm:three-long-paths} applies, since the minimum of $L,r,s$ is at least $h/6$. Increasing $C_{10}$ to dominate six times the earlier constants yields the result for every $d,r$.
\end{proof}

\begin{theorem}[Asymptotic classification of distinct-root two-leaf graphs]\label{thm:distinct-root-global}
There is an absolute integer $N_1$ such that every distinct-root graph $A_{m,d;r,s}$ of order $N\ge N_1$ is uniformly prime if and only if $\alpha(G)\ge\lceil N/2\rceil$, equivalently $m$ is even or at least one arm is odd.
\end{theorem}
\begin{proof}
Choose $d\le m-d=L$ and $r\le s$. By the argument of Corollary~\ref{cor:distinct-two-short}, with its constant increased to at least $C_{10}$, every sufficiently large counterexample has $L,s\ge C_{10}T^{0.525}$. Theorem~\ref{thm:double-short} rules out this possibility. Since $N\le4T$, a sufficiently large absolute order cutoff works.
\end{proof}
Thus both common-root and distinct-root graphs have a global finite reduction. Neither of these two order cutoffs has yet been made numerical.

\subsection{A short cycle, possibly accompanied by a short arm}
For a positive-stem fork $F_{m,d;r,s}$, use a tadpole core of order $m+t$, containing the entire cycle and $t$ reserved stem edges. Denote the stem ends by $p_0,p_1$ and the arm incidences by $a_0,a_1$. The attachment $p_0$ is the tip of the reserved stem. For the other two-root core choose one of the following layouts.

\emph{Cycle-only absorption.} Reserve two lengths $u,v$ on two distinct incidences in the list $(p_1,a_0,a_1)$, forming the usual consecutive path core at the branch. Put $h=\min(d,r,s)$ and assume $m\le h/3$. With $w(x)$ denoting the reserve at incidence $x$, the units have orders
\[
 (m+t,\ u+v+1,\ d-1-t-w(p_1),\ r-w(a_0),\ s-w(a_1)).
\]
Unit 2 is a stem pair, and units 3 and 4 are pendant blocks.

\emph{Cycle-and-arm absorption.} Instead absorb the whole short arm $r$ and one stub of length $u$ (on the first or second incidence in $(p_1,a_1)$) into a consecutive path core at the branch. Put $h=\min(d,s)$ and assume $m+r\le h/3$. The orders are
\[
 (m+t,\ r+u+1,\ d-1-t-w(p_1),\ s-w(a_1)).
\]
Unit 2 is again the stem pair, and unit 3 is the remaining pendant block. In either layout let every reserve vary over twenty-four choices of its prescribed parity in $[8,55]$.

\begin{figure}[htbp]
\centering
\begin{tikzpicture}[font=\small,dot/.style={circle,fill=black,inner sep=1.7pt},root/.style={circle,fill=blue!70!black,inner sep=2.7pt}]
\node[root] (x) at (0,0) {};
\draw[blue!70!black,very thick] (x) to[bend right=42] (-1,.8) to[bend right=42] (-1,-.8) to[bend right=42] (x);
\node at (-.85,0) {$m$};
\draw[blue!70!black,very thick] (x)--(.9,0);
\draw (.9,0)--(1.5,0);\node at (2,0) {$\cdots$};\draw (2.5,0)--(3,0);
\node[root] (y) at (3.7,0) {};
\draw[orange!80!black,very thick] (3,0)--(y);
\draw[orange!80!black,very thick] (y)--(4.3,.55)--(4.9,.8);
\node[dot] at (4.3,.55) {};\node[dot] at (4.9,.8) {};
\draw (y)--(4.3,-.55);\node at (4.8,-.8) {$\cdots$};\node[dot] at (5.2,-.94) {};
\node[above] at (2,.2) {$d$};\node[above] at (4.6,.8) {$r$};
\node[below] at (4.7,-.95) {$s$};
\node[below] at (-.2,-1.12) {cycle-plus-stub core};
\node[below] at (3.6,-1.12) {short-arm core};
\end{tikzpicture}
\caption[Cycle and arm absorption in a fork]{The blue core contains the entire cycle and reserved stem stub; the orange core contains the short arm and a branch stub. The remaining stem vertices form a pair and the long arm is a pendant block. A variant uses two bounded stubs at the branch instead of absorbing the short arm.}
\label{fig:short-cycle-arm-cores}
\end{figure}
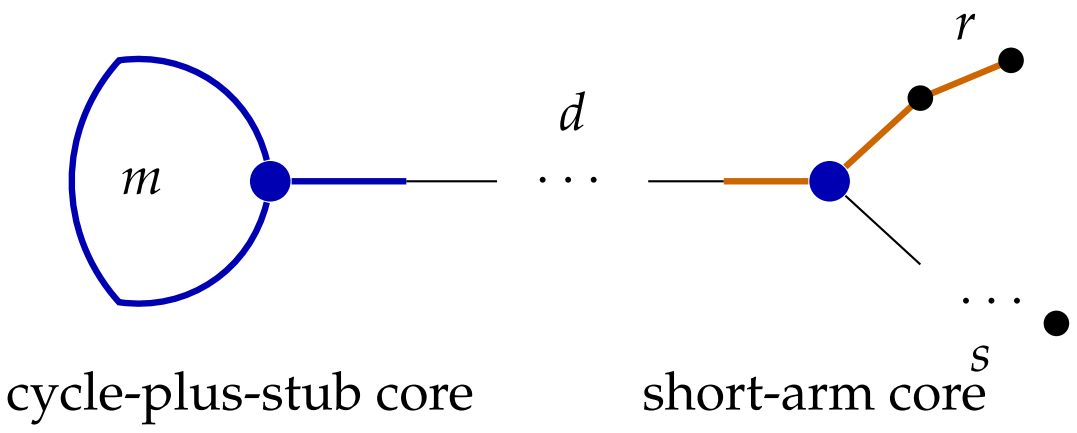

In the tadpole core, a direction bit zero puts the $m$ cycle labels at the lower end and the consecutive stem stub at the upper end; bit one reflects the layout. On the cycle use a Hamiltonian coprimality ordering, starting at the cycle endpoint adjacent to the stem stub as its root. For odd $m$ we require the cycle interval to start odd. For even $m$ we require its two endpoints to be nonconstant affine functions of reserves. The cycle block must later avoid multiples of $Q_m$ at both ends. This is a different arithmetic condition from avoidance of the unique multiple of $Q_k$ in the entire graph interval.

Tables~\ref{tab:cycle-C} and~\ref{tab:cycle-B} specify all admissible parities and outer-exception cases. Input bits are $(m,d,r,s,a)$. The five cell groups are stub indices, unit order, reserve parities, core directions and stem pair-assignment bit. The first cell group consists of two distinct indices in $(p_1,a_0,a_1)$ in the cycle-only layout, or one index in $(p_1,a_1)$ in the cycle-and-arm layout. Reserve bits are $t,u,v$ or $t,u$, respectively. The remaining flags have the previous meanings. Every ordinary attachment and proper boundary must be nonconstant. The parity and exceptional far-endpoint tests are those from Section~\ref{nav:sec:short-arm}. A cycle-core outer endpoint with no external attachment is permitted only in the odd-cycle case, with the cycle block starting odd. For even $m$ the two affine endpoints of the cycle block are checked for nonconstancy in the table. These conditions suffice for the following selection argument.

\begin{table}[htbp]
\centering\scriptsize\setlength{\tabcolsep}{4pt}
\begin{tabular}{c|lll}
\toprule
Input & No outer exception & Left exception & Right exception\\
\midrule
00000 & 01 20143 000 11 0 & 01 30142 000 00 0 & 01 20143 000 11 0\\
00001 & 01 20143 000 01 0 & 01 20143 000 01 0 & 01 20143 000 01 0\\
00010 & 01 20143 000 11 0 & 01 30142 010 00 1 & 01 20143 000 11 0\\
00011 & 01 20143 000 01 0 & 01 20143 000 01 0 & 01 20143 001 01 0\\
00100 & 01 20143 000 11 0 & 01 30142 000 10 0 & 01 20143 000 11 0\\
00101 & 01 20143 000 01 0 & 01 20143 000 01 0 & 01 20143 000 01 0\\
00110 & 01 20143 000 11 0 & 01 30142 000 00 0 & 01 20143 000 11 0\\
00111 & 01 20143 001 01 0 & 01 20143 001 01 0 & 01 20143 001 01 0\\
01000 & 01 20143 000 01 0 & 01 30142 000 00 1 & 01 20143 000 01 0\\
01001 & 01 20143 000 01 0 & 01 20143 000 11 0 & 01 20143 000 01 0\\
01010 & 01 20143 000 01 0 & 01 30142 000 00 0 & 01 20143 001 01 0\\
01011 & 01 20143 000 01 0 & 01 20143 000 11 0 & 01 20143 000 01 0\\
01100 & 01 20143 000 01 0 & 01 30142 000 00 1 & 01 20143 000 01 0\\
01101 & 01 20143 000 01 0 & 01 20143 000 11 0 & 01 20143 000 01 0\\
01110 & 01 20143 001 01 0 & 01 30142 000 00 0 & 01 20143 001 01 0\\
01111 & 01 20143 000 01 0 & 01 20143 000 11 0 & 01 20143 000 01 0\\
10010 & 01 20143 001 01 0 & 01 30142 110 10 0 & 01 20143 001 01 0\\
10011 & 01 20143 100 01 0 & 01 30142 010 00 1 & 01 20143 100 01 0\\
10100 & 01 20143 001 01 0 & 01 30142 010 00 0 & 02 20134 001 01 0\\
10101 & 01 20143 011 01 1 & 02 40132 010 00 1 & 01 20143 011 01 1\\
10110 & 01 20143 001 01 0 & 01 30142 010 00 1 & 01 20143 001 01 0\\
10111 & 01 20143 011 01 1 & 01 21403 001 01 0 & 01 20143 100 01 0\\
11000 & 01 20143 010 01 0 & 01 30142 001 00 0 & 01 21340 000 10 0\\
11001 & 01 20143 000 01 1 & 01 01243 000 00 1 & 01 20143 000 01 1\\
11110 & 01 21403 001 01 0 & 01 30142 010 00 0 & 01 30142 010 00 1\\
11111 & 01 20143 001 01 0 & 01 20143 001 01 0 & 01 20143 001 01 0\\
\bottomrule\end{tabular}
\caption{Cycle-only absorption layouts for positive-stem forks. Input parities: $(m,d,r,s,a)$.}
\label{tab:cycle-C}
\end{table}

\begin{table}[htbp]
\centering\scriptsize\setlength{\tabcolsep}{4pt}
\begin{tabular}{c|lll}
\toprule
Input & No outer exception & Left exception & Right exception\\
\midrule
00000 & 1 2103 00 00 0 & 1 3012 00 00 0 & 1 2103 00 00 0\\
00001 & 1 2103 00 00 0 & 1 2103 00 10 0 & 1 2103 00 00 0\\
00010 & 1 2103 00 00 0 & 1 3012 00 10 0 & 1 2103 00 00 0\\
00011 & 1 2103 00 00 0 & 1 2103 00 10 0 & 1 2103 00 00 0\\
00100 & 1 2103 00 11 0 & 1 3012 00 00 0 & 1 2103 00 11 0\\
00101 & 1 2103 00 00 0 & 1 2103 00 00 0 & 1 2103 00 00 0\\
00110 & 1 2103 00 11 0 & 1 3012 00 01 0 & 1 2103 00 11 0\\
00111 & 1 2103 00 00 0 & 1 2103 00 00 0 & 1 2103 00 00 0\\
01000 & 1 2103 00 10 0 & 1 3012 00 00 1 & 1 2103 00 10 0\\
01001 & 1 2103 00 00 0 & 1 2103 00 00 0 & 1 2103 00 00 0\\
01010 & 1 2103 00 10 0 & 1 3012 00 00 1 & 1 2103 00 10 0\\
01011 & 1 2103 00 00 0 & 1 2103 00 00 0 & 1 2103 00 00 0\\
01100 & 1 2103 00 00 0 & 1 3012 00 00 0 & 1 2103 00 00 0\\
01101 & 1 2103 00 01 0 & 1 2103 00 11 0 & 1 2103 00 01 0\\
01110 & 1 2103 00 00 0 & 1 3012 00 01 0 & 1 2103 00 00 0\\
01111 & 1 2103 00 01 0 & 1 2103 00 11 0 & 1 2103 00 01 0\\
10010 & 1 2103 01 00 0 & 1 3012 10 00 1 & 0 2130 00 10 0\\
10011 & 1 2103 10 10 0 & 0 0132 01 01 1 & 1 2103 10 10 0\\
10100 & 1 2103 00 01 0 & 1 3012 10 10 1 & 1 2103 00 01 0\\
10101 & 1 2103 10 01 0 & 1 3012 00 00 0 & 1 2103 10 01 0\\
10110 & 1 2103 00 01 0 & 1 3012 00 00 0 & 1 2103 00 01 0\\
10111 & 1 2103 01 00 0 & 1 2103 01 00 0 & 1 2103 10 01 0\\
11000 & 1 2103 00 00 0 & 1 3012 01 00 0 & 0 2130 00 10 0\\
11001 & 1 2103 01 01 1 & 0 0132 00 00 1 & 1 2103 01 01 1\\
11110 & 1 2103 01 00 0 & 1 3012 00 00 0 & 1 3012 00 00 0\\
11111 & 1 2103 00 01 0 & 1 2103 00 01 0 & 1 2103 00 01 0\\
\bottomrule\end{tabular}
\caption{Cycle-and-arm absorption layouts for positive-stem forks. Input parities: $(m,d,r,s,a)$.}
\label{tab:cycle-B}
\end{table}

\begin{lemma}[Completing cycle-plus-stub cores]\label{lem:cycle-plus-stub}
In either layout, with the stated short-length condition, suppose $h\ge30000$ and $T=\max(m,d,r,s)\le10h$. Then admissibility implies uniform primality. The same holds for sufficiently large $T$ if $h\ge C_{11}T^{0.525}$ for an absolute constant $C_{11}$.
\end{lemma}
\begin{proof}
Every reserve varies by at most $46$, and occurs positively in one core unit and negatively in another unit. All proper unit boundaries and half boundaries vary by at most $138$. Each root-specific affine label has coefficients in $\{-1,0,1\}$, so it also varies by at most $138$. Each noncore block has order at least $h/2-56$. The common windows therefore have lengths at least
\[
 h/2-57-4k-552-3300=h/2-3909-4k.
\]
Indeed the two window endpoints vary by at most $276$ each, so intersection loses at most $552$ before raising the lower endpoint to $3300$. In the explicit regime $N\le31h$, and the lower bound is $10691$ at $h=30000$, exceeding $h/5$ for all larger $h$ by the same monotonicity estimates as before. The relative prime gaps supply quartets; the asymptotic short-interval bound does the same for $h\ge C_{11}T^{0.525}$.

There are at most four ordinary attachments, four proper unit boundaries and one interior branching label. The weak-value and exceptional-label exclusions therefore remove at most nine twenty-fourths of the reserve tuples. For even $m$ there are also the two cycle endpoint congruences modulo $Q_m$ to avoid. Each endpoint has at least one nonzero reserve coefficient, necessarily $1$ or $-1$. Holding all other reserves fixed, the remaining variable advances by two, invertible modulo the odd integer $Q_m$. For $m=4$, $Q_4=3$ and the endpoint differences equal three, so the two forbidden congruences coincide; they remove exactly one third of the tuples. For even $m\ge6$, $Q_m\ge15$, hence each congruence removes at most two of twenty-four choices, giving a total of at most four twenty-fourths. (An even cycle has length at least four.) Thus in every case fewer than all tuples are forbidden. For odd $m$ the cycle-start parity suffices without these congruences. The chosen cycle block is Hamiltonian by Theorem~\ref{thm:interval-hamiltonicity}; attach its reserved stem consecutively.

Use one of the at least two coprime prime jumps at each ordinary attachment, avoiding $z$ at the directed neighbor of a paired landing, and apply the directed or central-path lemmas as appropriate. The exceptional odd far-endpoint option is legitimate by Lemma~\ref{lem:directed-odd-exception}. Any odd exterior exceptional core attachment is completed by a dyadic jump to the adjacent half, whose order is at least $h/2-56$; the core order is at most $h/3+111$. Thus $J\ge n+6k+1$ follows from $h/6\ge168+6K(h)$ in the explicit regime, or eventually in the asymptotic regime. This completes the half paths and pendant blocks just as in the earlier theorems.
\end{proof}

\begin{theorem}[Two long paths in an off-cycle fork]\label{thm:fork-two-long}
There is an absolute constant $C_{12}$ such that, for all sufficiently large $T=\max(m,d,r,s)$, the independence criterion classifies $F_{m,d;r,s}$, $d\ge1$, whenever
\[
 \min(d,s)\ge C_{12}T^{0.525}.
\]
In particular there is no lower bound on $m$ or $r$. The analogous conclusion with $\min(m,s)\ge C_{10}T^{0.525}$ was proved in Theorem~\ref{thm:double-short}.
\end{theorem}
\begin{proof}
First the cycle-only layout and Lemma~\ref{lem:cycle-plus-stub}, together with the all-long theorem when $m\ge\min(d,r,s)/3$, classify graphs with $\min(d,r,s)\ge C'T^{0.525}$ for a sufficiently large absolute constant $C'$. Now take $h=\min(d,s)$. If $m+r\le h/3$, apply the cycle-and-arm layout. Otherwise either $m\ge h/6$ or $r\ge h/6$. In the former case the short-arm theorem applies, and in the latter the cycle-only result just established applies. Choosing $C_{12}$ at least six times the relevant constants yields the theorem.
\end{proof}

The four new layout tables, their affine conditions, the extra modular cycle constraints, and complete sample labelings are independently checked by \texttt{verify\_double\_absorption.py}.

\begin{corollary}[Localization of the remaining off-cycle fork cases]\label{cor:fork-both-arms-short}
For an absolute constant $K''$, any counterexample of positive-stem fork form with sufficiently large $T=\max(m,d,r,s)$ has
\[
 r,s<K''T^{0.525},\qquad m\ge K''T^{0.525}.
\]
Thus the only unresolved asymptotic structural form is a fork with two relatively short arms and a long cycle.
\end{corollary}
\begin{proof}
Order $r\le s$ and choose $K''\ge\max(C_{10},C_{12})$. If $s\ge K''T^{0.525}$ and either $m$ or $d$ meets the same bound, one of the two-long-path theorems applies. Otherwise $m+d=O(T^{0.525})$ and $s=T$ for large $T$. Either the balanced-arm bound with cycle--stem size $m+d$ applies, or $r=O(T^{0.525})$ and the longer-arm theorem applies. Hence $s$ must be short, and so is $r$. If also $m<K''T^{0.525}$ then $d=T$ for sufficiently large $T$. The linear-logarithmic stem cutoff of Corollary~\ref{cor:sharper-stem-cutoff} applies because $m+r+s=O(T^{0.525})$. This proves both assertions.
\end{proof}

\section{The remaining forks and a global finite reduction}\label{nav:sec:global-two-leaf}
The preceding sections reduce the last asymptotic obstruction to a positive-stem fork with both arms short and the cycle long. We complete this reduction by treating a long stem and a short stem separately. The new arithmetic ingredient is that a large exceptional label determines the small prime divisors of every other label by their differences from it. This permits jumps that are products of two small factors, even from a root whose numerical value cannot be changed.

\subsection{Coprime jumps from an exceptional reference label}
\begin{lemma}[Two-factor jumps]\label{lem:two-factor-jump}
For a positive integer $N$ put $k=2\lceil3\sqrt N\rceil$. For all sufficiently large $N$, $Q_k>N-1$. Suppose that $z,x$ belong to an interval of order $N$, $Q_k\mid z$, and $x\ne z$. For every fixed $c>0$, every interval $[A,B]\subseteq[1,N-1]$ of length $B-A\ge cN^{0.525}$ contains an odd positive integer $J$ coprime to $x$. In fact $J$ can be chosen as $pq$, where $p$ is an odd prime and both $p,q<k$; there are arbitrarily many such distinct choices for large $N$, uniformly in $x,z,A,B$.
\end{lemma}
\begin{proof}
The assertion about $Q_k$ follows from Lemma~\ref{lem:strong-primorial-k}, since $k$ exceeds the logarithmic parameter for large $N$. Write $R=|x-z|$, so $1\le R<N$. By two applications of Bertrand's postulate there are two distinct odd primes strictly between $\sqrt N$ and $4\sqrt N+4$ (rounding the starting point upward). Their product exceeds $N$, so at least one, denoted $p$, does not divide $R$. For large $N$ it lies below $k$.

The integers $q$ in $[A/p,B/p]$ form an interval of length $\gg_c N^{0.025}$, and $1\le q<\sqrt N$ for its positive integer elements. Choose $q$ coprime to $2R$. To justify existence uniformly, write $w=\omega_{\rm p}(2R)$ for the number of distinct prime divisors. Inclusion--exclusion counts at least
\[
 M\prod_{\ell\mid 2R,\ \ell\ {\rm prime}}(1-1/\ell)-2^w
 \ \ge\ \frac{M}{w+1}-2^w
\]
coprime integers in any interval of $M$ consecutive integers, since the $i$th distinct prime is at least $i+1$. Also $w=O(\log N/\log\log N)$, by bounding the product of $w$ primes below by $(w+1)!$. Thus $(w+1)2^w=N^{o(1)}=o(N^{0.025})$. Subdividing the $q$ interval into any fixed number of equal subintervals proves the stronger multiplicity assertion. One could also use Iwaniec's stronger Jacobsthal bound~\cite{Iwaniec1978}.

Every odd prime dividing $pq$ lies below $k$ and hence divides $z$. It does not divide $R$, so does not divide $x$. As $pq$ is odd, this proves $\gcd(x,pq)=1$.
\end{proof}

In particular, whenever $z$ is a full outer endpoint and a paired half has a central jump window of length $\gg N^{0.525}$ from a root $x\ne z$, this lemma gives an odd coprime jump without any weak-label exclusion. Its landing has parity opposite to $x$. The exceptional reference label is not a central neighbor of the landing, provided the central margins are at least $2k$. We continue to require an odd root at an even far endpoint, and an odd root at an exceptional odd far endpoint (Lemma~\ref{lem:directed-odd-exception}).

\subsection{Both cycle and stem long}
Write $F_{m,d;r,s}$ for a positive-stem fork and let $h=\min(m,d)$, $T=\max(m,d,r,s)$, $N=m+d+r+s$. Use a core $H$ consisting of the path formed by both arms and their branch, of order $r+s+1$. It is labeled consecutively from the first leaf, or in the reflected direction. At the cycle root, reserve lengths $u,v$ on two distinct incidences of the ordered list $(c_0,c_1,p_0)$, where $c_0,c_1$ are the cycle ends and $p_0$ the stem end. Form the usual consecutive path core $V$; its tips and original root have offsets $0,u,u+v$ in their specified order. Write $p_1$ for the attachment of the stem at the branch of $H$, with offset $r$ before reflection. The unit orders, in codes $0,1,2,3$, are
\[
 (r+s+1,\ u+v+1,\ m-1-w(c_0)-w(c_1),\ d-1-w(p_0)),
\]
where $w$ records reserved lengths, zero if unreserved. Units 2 and 3 are pairs. Each reserve varies over ten choices of its parity in $[8,27]$.

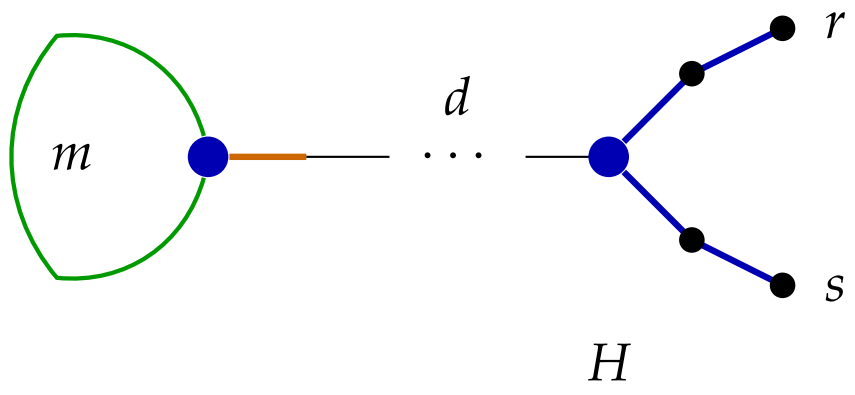
\begin{figure}[htbp]
\centering
\begin{tikzpicture}[font=\small,dot/.style={circle,fill=black,inner sep=1.7pt},root/.style={circle,fill=blue!70!black,inner sep=2.7pt}]
\node[root] (x) at (0,0) {};
\draw[green!60!black,thick] (x) to[bend right=40] (-1,.8) to[bend right=40] (-1,-.8) to[bend right=40] (x);
\draw[orange!80!black,very thick] (x)--(.65,0);
\draw (.65,0)--(1.2,0);\node at (1.65,0) {$\cdots$};\draw (2.1,0)--(2.65,0);
\node[root] (y) at (2.65,0) {};
\draw[blue!70!black,very thick] (y)--(3.2,.55)--(3.8,.85);
\draw[blue!70!black,very thick] (y)--(3.2,-.55)--(3.8,-.85);
\node[dot] at (3.2,.55) {};\node[dot] at (3.8,.85) {};
\node[dot] at (3.2,-.55) {};\node[dot] at (3.8,-.85) {};
\node[above] at (1.65,.14) {$d$};\node at (-.9,0) {$m$};
\node at (4.15,.87) {$r$};\node at (4.15,-.87) {$s$};
\node[below] at (2.65,-1.1) {$H$};
\end{tikzpicture}
\caption[The two-arm path core of a fork]{The entire path formed by the two arms is a single core $H$. A bounded core at the cycle root reserves two incident stubs; the stem and cycle remainders are paired blocks.}
\label{fig:both-arms-path-core}
\end{figure}

The layout tests are those of Section~\ref{nav:sec:short-arm}, with the following modification. The core $H$ can be an outer unit only on the side carrying the exceptional full endpoint $z$. Then the branch receives an interior label $x\ne z$ and the jump to the corresponding stem half is made by Lemma~\ref{lem:two-factor-jump}, not a prime quartet. Nonconstancy of this branch label and of the proper boundary immediately adjoining this outer core is not required: $z$ is at its leaf, not on that boundary. All other proper boundaries and ordinary attachment labels must be nonconstant. An exterior attached tip of $V$ must be an odd exceptional label, attached to its adjacent half of odd far parity. An exceptional paired far endpoint and its root must both be odd. Table~\ref{tab:last-long} verifies these conditions for all admissible parities.

The five cell groups are the two indices in $(c_0,c_1,p_0)$, the unit order, the reserve parities, the directions of $H,V$ (zero increasing in their specified path orders, one decreasing), and the assignment bits for $(c_0,c_1)$ and $(p_0,p_1)$. Input bits are $(m,d,r,s,a)$ and columns have the same exception conventions as before.

\begin{table}[htbp]
\centering\scriptsize\setlength{\tabcolsep}{4pt}
\begin{tabular}{c|lll}
\toprule
Input & No outer exception & Left exception & Right exception\\
\midrule
00000 & 02 2013 01 01 01 & 02 0213 00 01 00 & 02 2013 10 01 11\\
00001 & 02 2013 01 01 01 & 02 0213 00 01 00 & 02 2130 00 01 00\\
00010 & 02 2013 00 01 00 & 02 0213 00 11 00 & 02 2130 00 01 00\\
00011 & 02 2013 00 01 00 & 02 0213 00 01 00 & 02 2013 00 11 00\\
00100 & 02 2013 00 11 00 & 02 0213 00 01 00 & 02 2130 00 11 00\\
00101 & 02 2013 00 01 00 & 02 0213 00 01 00 & 02 2013 00 01 00\\
00110 & 02 2013 10 01 10 & 02 0213 00 01 00 & 02 2013 10 01 10\\
00111 & 02 2013 00 01 00 & 02 1203 01 00 00 & 02 2130 00 01 00\\
01000 & 02 2013 10 01 11 & 02 0213 10 01 01 & 02 2130 00 01 00\\
01001 & 02 2013 00 01 00 & 02 0213 00 01 00 & 02 2013 01 01 01\\
01010 & 02 2013 00 01 00 & 02 0213 00 01 00 & 02 2013 00 01 00\\
01011 & 02 2013 00 11 00 & 02 0213 00 01 00 & 02 2130 00 01 00\\
01100 & 02 2013 00 01 00 & 02 0213 00 01 00 & 02 2013 00 11 00\\
01101 & 02 2013 00 01 00 & 02 0213 00 11 00 & 02 2130 00 11 00\\
01110 & 02 2013 10 01 10 & 02 0213 00 01 00 & 02 2130 00 01 00\\
01111 & 02 2013 00 01 00 & 02 0213 00 01 00 & 02 2013 00 01 00\\
10010 & 02 2013 01 11 01 & 02 0213 01 11 01 & 02 2130 01 11 01\\
10011 & 02 2013 00 01 00 & 02 0213 00 01 00 & 02 2130 00 01 00\\
10100 & 02 2013 01 01 01 & 02 0213 01 01 01 & 02 2130 01 01 01\\
10101 & 02 2013 00 11 00 & 02 0213 00 11 00 & 02 2130 00 11 00\\
10110 & 02 2013 00 01 00 & 02 0213 00 01 00 & 02 2130 01 01 01\\
10111 & 02 2013 10 01 00 & 02 1203 10 00 00 & 02 2013 10 01 00\\
11000 & 02 2013 00 01 00 & 02 0213 00 01 00 & 02 3012 00 00 00\\
11001 & 02 2013 10 01 01 & 02 2013 10 01 11 & 02 2130 00 01 00\\
11110 & 02 2013 00 01 00 & 02 0213 00 01 00 & 02 2013 00 01 00\\
11111 & 02 2013 10 01 00 & 02 1203 10 00 00 & 02 2130 00 01 00\\
\bottomrule\end{tabular}
\caption{Two-arm core layouts for positive-stem forks with a long cycle and stem.}
\label{tab:last-long}
\end{table}

\begin{theorem}[Long cycle and stem, arbitrary arms]\label{thm:long-cycle-stem}
There exists an absolute constant $C_{13}$ such that, for sufficiently large $T$, every positive-stem fork with
\[
 \min(m,d)\ge C_{13}T^{0.525}
\]
is uniformly prime if and only if it satisfies the independence criterion. There is no lower bound on the two arm lengths.
\end{theorem}
\begin{proof}
Take $k=2\lceil3\sqrt N\rceil$, as in Lemma~\ref{lem:two-factor-jump}. In this regime $k=o(h)$. Each unit boundary and each specified attachment label varies by at most $36$, since its reserve coefficients lie in $\{-1,0,1\}$. For ordinary roots, even after intersection over the reserves and raising the lower bound to $3300$, common central jump windows have length at least $h/2-28-1-4k-144-3300>h/3$ for all sufficiently large $T$. (The two window endpoints vary by at most $72$ each.) Baker--Harman--Pintz gives quartets of primes in each window when $C_{13}$ is large enough. Each ordinary root has at most one weak value (divisible by at least three of the quartet), because the possible-label diameter is at most $36$.

Use at most four weak exclusions, three proper-boundary exclusions and two interior-branching-label exclusions, as before. When $H$ is outer, its branch and its adjacent proper boundary are exempt, because the exceptional label is at an outer leaf, while the other leaf and the branch have distinct labels. When an exterior tip of $V$ is exceptional it too is exempt. All remaining exclusions are nonconstant affine equalities by the table. The ten-by-ten reserve grid admits a tuple avoiding at most nine forbidden equalities. Label both cores consecutively.

Apply the ordinary prime jumps with central-neighbor avoidance, or the two-factor jump from the outer $H$ branch when needed. The latter window has length at least $h/2-28-1-4k>h/3$, and its root differs from the reference label $z$. If a tip of $V$ is exterior exceptional, its order is bounded by $55$ and the adjacent half is long enough for the usual dyadic jump ($J\ge n+6k+1$ since $k=o(h)$). All paired paths are constructed by Lemmas~\ref{lem:directed-central-path} and~\ref{lem:directed-odd-exception}. Joining consecutive inner endpoints restores the stem and cycle. Necessity is the independence obstruction.
\end{proof}

\subsection{A very long cycle with three short external paths}
When the cycle dominates all three external lengths, we introduce a variable long stub in the cycle rather than attempting to label a small tripod by all the labels of one fixed interval.

\begin{theorem}[Cycle dominance with arbitrary external paths]\label{thm:cycle-dominant-fork}
For sufficiently large $m$, every positive-stem fork satisfying
\[
 d+r+s\le m/2^{31}
\]
is uniformly prime if and only if it satisfies the independence criterion.
\end{theorem}

Here is the layout for its proof. Split the cycle at a second vertex into paths of lengths $L_1,L_2$ with $L_1$ even and $|L_i-m/2|\le2$, $L_1+L_2=m$. Denote the two incidences at the original root by $c_0,q_0$ and at the second vertex by $c_1,q_1$, respectively, so that $(c_0,c_1)$ and $(q_0,q_1)$ correspond to the two arcs.

Use three cores: $H$ is the path formed by both arms, of order $r+s+1$; $U$ is the path from the stem vertex immediately preceding the branch, along the rest of the stem to the cycle root and then along a reserved cycle stub of length $u$, of order $d+u$; $W$ is a path of order $v+1$ from the second cycle vertex along a reserved stub of length $v$. For $d=1$, the stem tip of $U$ is the cycle root itself. The branch of $H$ and stem tip of $U$ must be connected by a single direct edge. The unit orders, in codes $0,1,2,3,4$, are
\[
 (r+s+1,\ d+u,\ v+1,\
 L_1-1-w(c_0)-w(c_1),\
 L_2-1-w(q_0)-w(q_1)).
\]
The first three units are the cores and the last two are pairs. The stub choices select one incidence at each cycle vertex. The core labelings are consecutive, with chosen directions from the first leaf of $H$, the stem tip of $U$ and the second cycle vertex of $W$, respectively.

\begin{figure}[htbp]
\centering
\begin{tikzpicture}[font=\small,dot/.style={circle,fill=black,inner sep=1.7pt},root/.style={circle,fill=blue!70!black,inner sep=2.7pt}]
\node[root] (x) at (0,0) {};\node[root] (y) at (3,0) {};
\draw[orange!85!black,very thick] (x) to[bend left=30] (.65,.48);
\draw[green!60!black,thick] (.65,.48) to[bend left=30] (y);
\draw[green!60!black,thick] (x) to[bend right=33] (2.45,-.38);
\draw[teal!70!black,very thick] (2.45,-.38) to[bend right=22] (y);
\draw[orange!85!black,very thick] (x)--(-.6,0);
\node[dot] at (-.6,0) {};\node at (-.91,0) {$\cdots$};
\draw[orange!85!black,very thick] (-1.28,0)--(-1.7,0);
\node[dot] (u) at (-1.7,0) {};
\node[root] (b) at (-3.12,0) {};
\draw[blue!70!black,very thick] (b)--(-3.78,.57)--(-4.25,.83);
\draw[blue!70!black,very thick] (b)--(-3.78,-.57)--(-4.25,-.83);
\node[dot] at (-3.78,.57) {};\node[dot] at (-4.25,.83) {};
\node[dot] at (-3.78,-.57) {};\node[dot] at (-4.25,-.83) {};
\draw[very thick,dashed] (b)--node[above] {bridge} (u);
\node[below] at (-3.5,-1) {$H$};
\node[below] at (-.85,-.22) {$U$};
\node[below] at (3,-.95) {$W$};
\node[above] at (1.5,.98) {$L_1$};
\node[below] at (1.5,-.82) {$L_2$};
\end{tikzpicture}
\caption[Variable cycle stub and direct bridge]{The blue path core $H$ contains the two arms. The orange core $U$ contains the stem up to the branch-adjacent vertex and a variable long cycle stub; the teal core $W$ is at a second vertex of the cycle. The dashed graph edge is the direct bridge from $H$ to $U$, while the green cycle remainders are paired blocks.}
\label{fig:cycle-dominant-cores}
\end{figure}
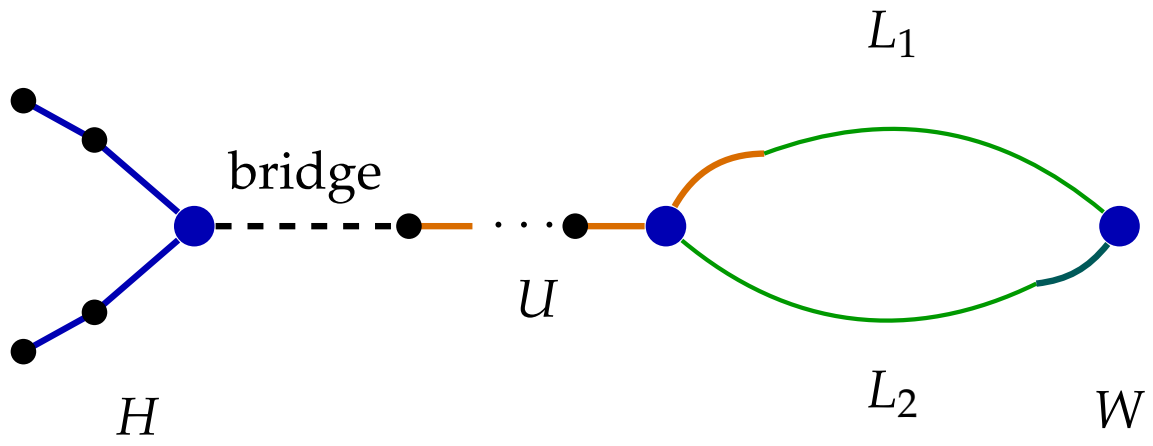

Numerically $H,U$ are adjacent units, with the stem tip of $U$ at the far end of its own interval from $H$. If $x$ is the branch label and $y$ is the stem-tip label, this gives
\[
 |x-y|=u+d+j,\qquad j\in\{r,s\},
\]
where $j$ is the inward arm length in $H$. We can therefore select the bridge difference first and infer $u$ from it. The reserve $v$ has twenty choices of its parity in $[8,47]$.

Table~\ref{tab:last-short} gives the required layouts. They have the following properties:
\begin{enumerate}
\item The bridge endpoints are not both even. The core $U$ is always interior, and $H$ can be exterior only at the exceptional full endpoint. If the bridge difference is odd and $H$ is interior, its branch label has coefficient $1$ or $-1$ in $v$.
\item The paired far endpoints satisfy the usual parity condition, and a paired far endpoint may be the exceptional value only when it and its root are odd. An exterior attachment of $W$ carrying the exceptional label must be odd and assigned to its adjacent half with odd far endpoint. A nonexceptional exterior attachment of $W$ is allowed when $z$ is at the opposite full endpoint.
\item If there is no exceptional full endpoint, all four proper boundaries, the four cycle-pair attachment labels, and the branch label of $H$ are nonconstant affine functions in $(u,v)$. All cores are interior in this case.
\end{enumerate}
The starting labels and core offsets determine these conditions by direct integer computation. Before reflection the ordinary cycle-pair labels of $U$ are at offsets $d-1,d+u-1$ and those of $W$ at $0,v$; the bridge stem tip is at offset zero. The table's first group selects a stub incidence (zero or one) at each cycle vertex. The next groups are the unit order, reserve parities, the three core-direction bits, and the two pair-assignment bits. Input bits are $(m,d,r,s,a)$; these suffice because $L_1$ is even and $L_2$ has the parity of $m$.

\begin{table}[htbp]
\centering\scriptsize\setlength{\tabcolsep}{4pt}
\begin{tabular}{c|lll}
\toprule
Input & No outer exception & Left exception & Right exception\\
\midrule
00000 & 01 32014 11 010 01 & 00 01234 10 010 10 & 00 24310 11 001 00\\
00001 & 01 32014 11 010 01 & 00 01234 10 010 10 & 00 24310 11 001 00\\
00010 & 01 32014 01 010 01 & 00 01234 10 110 10 & 00 24310 11 001 00\\
00011 & 01 32014 00 010 00 & 00 01234 00 010 00 & 00 20134 01 010 10\\
00100 & 01 32014 01 110 01 & 00 01234 10 010 10 & 00 24310 11 101 00\\
00101 & 01 32014 00 110 00 & 00 01234 00 110 00 & 00 20134 01 110 10\\
00110 & 01 32014 00 010 00 & 00 01234 00 010 00 & 00 20134 01 010 01\\
00111 & 01 32014 01 010 00 & 00 24013 01 010 11 & 00 23410 00 000 00\\
01000 & 01 32014 00 010 00 & 00 01234 01 011 00 & 00 23410 01 001 00\\
01001 & 01 32014 00 010 00 & 00 01234 01 011 00 & 00 20134 00 010 00\\
01010 & 01 32014 01 010 00 & 00 01234 01 111 00 & 00 23410 01 001 00\\
01011 & 01 32014 01 110 00 & 00 01234 01 011 00 & 00 23410 01 001 00\\
01100 & 01 32014 01 010 00 & 00 01234 01 011 00 & 00 23410 01 001 00\\
01101 & 01 32014 01 010 00 & 00 01234 01 011 00 & 00 23410 01 101 00\\
01110 & 01 32014 00 010 00 & 00 01234 01 011 00 & 00 23410 01 001 00\\
01111 & 01 32014 01 010 00 & 00 01243 11 011 00 & 00 20134 00 010 00\\
10010 & 01 32014 01 010 00 & 00 01234 10 110 10 & 00 20134 11 111 00\\
10011 & 01 32014 00 010 01 & 00 01234 00 010 00 & 00 23410 10 000 10\\
10100 & 01 32014 01 110 00 & 00 01234 10 010 10 & 00 20134 11 011 00\\
10101 & 01 32014 00 110 01 & 00 01234 00 110 00 & 00 23410 10 100 10\\
10110 & 01 32014 00 010 00 & 00 01234 00 010 00 & 00 23410 00 000 00\\
10111 & 01 32014 01 010 00 & 00 30124 00 010 00 & 00 20134 00 010 00\\
11000 & 01 32014 00 010 00 & 00 01234 00 010 00 & 00 20134 01 011 00\\
11001 & 01 32014 01 010 00 & 00 24103 01 000 11 & 00 23410 00 000 00\\
11110 & 01 32014 00 010 00 & 00 01234 00 010 00 & 00 20134 01 011 00\\
11111 & 01 32014 01 010 00 & 00 23104 01 001 11 & 00 23410 00 000 00\\
\bottomrule\end{tabular}
\caption{Cycle-dominant fork layouts, using a variable cycle stub.}
\label{tab:last-short}
\end{table}

\begin{proof}[Proof of Theorem~\ref{thm:cycle-dominant-fork}]
Let $N=m+d+r+s$ and $k=2\lceil3\sqrt N\rceil$. The bridge difference is chosen in
\[
 [m/2^{30},m/100].
\]
If it is even, both bridge labels must be odd, and the interval contains at least twenty powers of two for large $m$. If it is odd and $H$ is interior, choose twenty distinct primes in this interval (by the prime number theorem or the short-interval theorem). In either case take $u$ to be the selected difference minus $d+j$. It is positive, has the required parity, and lies below $m/100$ by the domination condition. Each choice of $u$ can be combined with each of the twenty reserve choices for $v$.

Suppose first there is no exceptional outer endpoint. All proper boundaries and cycle-root attachment labels vary by at most $m/100+38$ over these choices: each reserve contributes with sign $+1$ to its core order and $-1$ to its paired unit, so all relevant coefficients are $-1,0,1$. The half boundaries have the same bound. The paired halves have orders at least $m/4-m/200-O(1)$, because the chosen arc lengths differ from $m/2$ by at most two. A fixed-tuple jump window for a cycle attachment has length at least $m/4-m/200-4k-O(1)$. Intersecting over the tuples loses at most $4(m/100+38)$ in length; raising its lower endpoint above $\sqrt N$ loses $O(\sqrt N)$. Since $k=O(\sqrt N)$ and $N=O(m)$, the common windows have lengths greater than $m/6$ for large $m$. Choose four distinct primes in each such window, each exceeding $\sqrt N$. Over the full interval there is at most one weak value for each attachment: two distinct weak values would share at least two distinct primes of its quartet, whose product exceeds $N$ and could not divide their nonzero difference of magnitude less than $N$.

Exclude these at most four weak values, $z$ at the four proper boundaries, and $z$ at the interior attachment labels of $H$ and $U$ (the latter is already covered by a boundary if $d=1$). The two labels flanking a boundary have opposite parity, so only one equality per boundary is needed. This gives at most ten nonconstant affine exclusions, each ruling out at most twenty of the four hundred tuples. If the bridge uses an odd prime difference $P$, for each chosen $u$ at most one of its twenty choices of $v$ gives $P\mid x$, since the coefficient of $v$ in $x$ is $\pm1$ and $P>38$ for large $m$. This removes at most twenty further tuples. Thus some tuple survives. The direct bridge is coprime, as are all internal consecutive core edges; for each ordinary cycle attachment choose one of the at least two coprime prime jumps avoiding the exceptional directed neighbor. The parity conditions and directed lemma give both paths of each pair.

Now suppose $z$ is a full outer endpoint. If $H$ is interior, choose a bridge difference as above, and in the prime case select a $v$ avoiding the single forbidden choice. No proper-boundary or interior-branch exclusion for $z$ is needed. If $H$ is exterior its branch label $x$ is fixed, different from $z$, regardless of $u,v$. For even difference use a power of two as before; for odd difference choose one coprime to $x$ in the prescribed interval by Lemma~\ref{lem:two-factor-jump}. In either case infer $u$ and choose any $v$ of the specified parity. The direct edge is coprime. Since $U$ is interior even when $d=1$, there is no additional exterior attachment at its stem tip. Each ordinary cycle-pair attachment $x'\ne z$ has a central jump window of length $\gg m$, so the two-factor lemma supplies an odd coprime jump, independent of any affine or weak-label condition. It may use the exceptional odd far-endpoint lemma if the far endpoint carries $z$. If a tip of $W$ carries $z$, then it is odd and its adjacent half has odd far endpoint; its short core has order at most $48$, and the central dyadic window contains a power of two since the half has linear order and $k=O(\sqrt m)$. This completes every paired block. In both outer-exception and nonouter cases join the consecutive inner endpoints of the two pairs. The resulting cycle, stem and arms have exactly the prescribed lengths, and every label is used. Necessity is the independence condition.
\end{proof}

The two tables have $78$ cells each. Their parity, bridge and affine tests, two-factor jump computations, and complete sample labelings are checked in \texttt{verify\_global\_fork.py}.

\subsection{Asymptotic classification of all three forms}
\begin{theorem}[Global finite reduction for two-leaf unicyclic graphs]\label{thm:global-two-leaf}
There exists an absolute integer $N_*$ such that every connected unicyclic graph $G$ with exactly two leaves and order $N\ge N_*$ satisfies
\[
 \boxed{G\text{ is uniformly prime}\quad\Longleftrightarrow\quad
 \alpha(G)\ge\lceil N/2\rceil.}
\]
In particular the full independence criterion for this class is equivalent to finitely many graph instances.
\end{theorem}
\begin{proof}
For common roots and distinct cycle roots use Theorems~\ref{thm:common-root-global-asymptotic} and~\ref{thm:distinct-root-global}. For positive-stem forks suppose there is a sufficiently large counterexample. Put $T=\max(m,d,r,s)$ and $\beta=0.525$. By Corollary~\ref{cor:fork-both-arms-short}, $r,s=O(T^\beta)$. If $\min(m,d)\ge C_{13} T^\beta$, Theorem~\ref{thm:long-cycle-stem} applies. Otherwise at least one of $m,d$ is $O(T^\beta)$. If $m=O(T^\beta)$, then $d=T$ for large $T$ and $m+r+s=O(T^\beta)$, so the linear-logarithmic stem cutoff of Corollary~\ref{cor:sharper-stem-cutoff} applies. If $d=O(T^\beta)$, then $m=T$ for large $T$ and $d+r+s=O(T^\beta)=o(m)$, so Theorem~\ref{thm:cycle-dominant-fork} applies. In either case we obtain a contradiction. This exhausts the three structural forms. Since $N\le4T$, a sufficiently large absolute $N_*$ gives the claim.
\end{proof}
The reduction is unconditional. Section~\ref{nav:sec:effective-two-leaf} supplies a numerical value of a sufficient cutoff; the reduction itself does not settle all finite orders. It reduces the criterion to a finite global decision problem rather than an infinite family of fixed-parameter reductions.

\section{An explicit absolute order cutoff}\label{nav:sec:effective-two-leaf}
Theorem~\ref{thm:global-two-leaf} gives a global finite reduction without specifying its order threshold. We make it numerical using an explicit prime-counting estimate. The bound is generous and is not suggested as a feasible enumeration limit.

\subsection{Uniform numerical jump windows}
Let $T$ be the largest structural length and put
\[
 L=\log T,\qquad H=T/L^6,\qquad G_0=T/L^8.
\]
Throughout this section assume $L\ge20000$, so $T\le N\le4T$. The symbol $G_0$ is a numerical gap scale, not a graph.

\begin{lemma}[An explicit prime-window bound]\label{lem:effective-prime-window}
For every real $2\le x\le4T$, $(x,x+G_0]$ contains a prime. Consequently an interval in $[2,4T]$ of length at least $jG_0$ contains at least $j$ distinct primes exceeding its lower endpoint, for any positive integer $j$.
\end{lemma}
\begin{proof}
For $x\le G_0$, Bertrand's postulate at $\lfloor x\rfloor$ gives a prime strictly greater than $x$ and less than $2\lfloor x\rfloor\le x+G_0$. Otherwise use the explicit estimate of Fiori, Kadiri and Swidinsky~\cite[Corollary~14]{FioriKadiriSwidinsky2023}:
\[
 |\vartheta(y)-y|\le121.0961\,y(\log y/R)^{3/2}
       \exp(-2\sqrt{\log y/R}),\qquad
 R=5.5666305,\quad y\ge2.
\]
For $G_0\le y\le5T$,
\[
 0.99 L\le L-8\log L\le\log y\le2L.
\]
The first inequality holds at $L=20000$ since $\log20000<10$, and then by monotonicity of $(\log L)/L$. Thus the relative error is bounded above by
\[
 122(2L)^{3/2}\exp(-\sqrt{0.66L})<L^{-9}.
\]
To check the strict inequality at $L=20000$, compare logarithms: $\sqrt{0.66L}>114$, while $\log122+(3/2)\log2+(21/2)\log L<111.5$. The difference increases thereafter, with derivative $(\sqrt{0.66L}/2-21/2)/L>0$. Therefore
\[
 \vartheta(x+G_0)-\vartheta(x)>G_0-(2x+G_0)L^{-9}
 \ge G_0(1-9/L)>0.
\]
For the multiplicity assertion use consecutive subintervals of length $G_0$, with strict lower endpoints.
\end{proof}

For later comparisons note
\begin{equation}\label{eq:effective-scale}
 T^{1/4}>10^{10}L^{10},\quad
 H>10^8\sqrt T,\quad H>10^8L,\quad
 T>10^8H,\quad G_0<H/10^8.
\end{equation}
The first follows by taking logarithms at $L=20000$ and differentiating; the next two follow from it, and the last two from $L\ge20000$.

\begin{lemma}[Effective two-factor jumps]\label{lem:effective-two-factor}
In Lemma~\ref{lem:two-factor-jump} take $k=2\lceil3\sqrt N\rceil$. If $Q_k\mid z$, $x\ne z$, and $[A,B]\subseteq[1,N-1]$ has length at least $H/1000$, it contains an odd number $pq$ coprime to $x$, with $p$ an odd prime and $p,q<k$.
\end{lemma}
\begin{proof}
Write $R_0=|x-z|<N$. As in Lemma~\ref{lem:two-factor-jump}, two applications of Bertrand's postulate give a prime $p>\sqrt N$, $p<4\sqrt N+4\le9\sqrt T$, $p\nmid R_0$; both candidates lie below $k$. The interval of possible positive integers $q$ has at least
\[
 M\ge\sqrt T/(9000L^6)-1
\]
elements, each less than $\sqrt N<k$. If $w=\omega_{\rm p}(2R_0)$, then $w+1\le4L$. Also $2^w\le(8T)^{1/4}$: for $w\ge512$ use $(w+1)!\ge(w/2)^{w/2}\ge2^{4w}$ and $2R_0<8T$; for smaller $w$ the bound follows from $L\ge20000$. Hence
\[
 (w+1)2^w<8LT^{1/4}<M
\]
by~\eqref{eq:effective-scale}. Inclusion--exclusion as in Lemma~\ref{lem:two-factor-jump} supplies $q$ coprime to $2R_0$. All prime factors of $pq$ are odd, below $k$, and do not divide $R_0$, so they divide $z$ but not $x$.
\end{proof}

\subsection{Numerical applicability of the core constructions}
\begin{proposition}[Effective core regimes]\label{prop:effective-core-regimes}
If $L\ge20000$, each of the following primitive constructions works when its minimum long length $h$ is at least $H/100$ and its indicated short-length condition holds:
\begin{enumerate}
\item bounded cores with all structural lengths long (Section~\ref{nav:sec:unified-completion});
\item merged short connector (Section~\ref{nav:sec:short-connector}, $D\le h/3$);
\item short arm (Section~\ref{nav:sec:short-arm}, $r\le h/3$);
\item double absorption (Section~\ref{nav:sec:double-absorption}, $d+r\le h/3$), including the cycle-core variants ($m\le h/3$ or $m+r\le h/3$);
\item the long-cycle-and-stem construction (Section~\ref{nav:sec:global-two-leaf}), with arbitrary arms.
\end{enumerate}
In each case admissibility is equivalent to uniform primality, with no ratio restriction.
\end{proposition}
\begin{proof}
The first four constructions take $k=\max(100,2\lceil\log(2N)\rceil)$, the fifth $k=2\lceil3\sqrt N\rceil$. Respectively $k\le3L$ and $k\le13\sqrt T$; both give $Q_k>k(N-1)$ by Lemma~\ref{lem:strong-primorial-k} (its logarithmic estimate increases with $k\ge100$). The following bounds for windows of length at least $h/2-b_0-4k$, after raising the lower endpoint to $3300$, were proved in the indicated constructions. Their geometric derivations do not require a ratio bound.

\begin{table}[htbp]
\centering\small
\begin{tabular}{lrl}
\toprule
Construction & $b_0$ & Reference\\
\midrule
Bounded cores &4599&Theorem~\ref{thm:unified-core-completion}\\
Merged connector &7987&Lemma~\ref{lem:merged-root-windows}\\
Short arm &3597&Lemma~\ref{lem:short-arm-completion}\\
Double absorption &7987&Theorem~\ref{thm:double-short}\\
Cycle-plus-stub cores &3909&Lemma~\ref{lem:cycle-plus-stub}\\
Long cycle and stem &3473&Theorem~\ref{thm:long-cycle-stem}\\
\bottomrule
\end{tabular}
\caption{Common central jump-window bounds $h/2-b_0-4k$ for the primitive constructions.}
\label{tab:effective-core-windows}
\end{table}

By~\eqref{eq:effective-scale}, $h\ge H/100>10^6\sqrt T$, so each window has length
\[
 h/2-b_0-4k>h/3\ge H/300>4G_0.
\]
All upper endpoints are at most $N-1\le4T$. Lemma~\ref{lem:effective-prime-window} gives the necessary four primes exceeding $3300$. Weak-label, affine and modular exclusions and all parity tests are unchanged. The exceptional-tip dyadic inequalities in these proofs require at most $h/6\ge1600+6k$, again true by~\eqref{eq:effective-scale}. In the fifth construction the exceptional outer-arm branch has a window longer than $h/3>H/1000$, so Lemma~\ref{lem:effective-two-factor} applies. These checks verify the actual completion arguments, without the earlier power-law assumptions.
\end{proof}

\begin{corollary}[Effective mixed regimes]\label{cor:effective-mixed-regimes}
For $L=\log T\ge20000$:
\begin{enumerate}
\item If all positive structural lengths are at least $H/100$, the independence classification holds.
\item If the remaining structural lengths after omitting one connector, stem or arm have minimum at least $H/6$, the omitted length is unrestricted. For a positive-stem fork the same holds when the omitted length is the cycle.
\item For distinct roots, the longer arc and longer arm at least $H$ suffice. For positive-stem forks either $m,s\ge H$, $d,s\ge H$, or $m,d\ge H$ suffices, with the other lengths unrestricted.
\end{enumerate}
\end{corollary}
\begin{proof}
In item 2, use the primitive construction if the omitted length is at most one third the minimum of the others, and otherwise item 1, since all lengths exceed $H/18$. In item 3, apply double absorption or cycle-and-arm absorption if the two omitted lengths sum to at most one third the minimum $h\ge H$ of the other two. Otherwise one omitted length is at least $h/6$ and item 2 applies. The case $m,d\ge H$ follows directly from the fifth primitive construction.
\end{proof}

\subsection{Two dominant-length cases}
\begin{lemma}[Effective large cycles with short arms]\label{lem:effective-distinct-cycle}
A distinct-root graph with $r,s<H$ and $\log T\ge20000$ satisfies the independence classification, regardless of attachment distance.
\end{lemma}
\begin{proof}
In this proof write $L=\log T$ and $P=r+s+1\le3H$, and order $d\le m-d$. Necessarily $m-d=T$, so $T\le m\le2T$. If $d+P\le T/(10^7L^2)$, then $\log(2(d+P))\le2L$ and
\[
 3\cdot10^5(d+P)\log^2(2(d+P))\le0.12T<T-1.
\]
Theorem~\ref{thm:long-cycle-arc} applies.

Otherwise $d\ge T/(2\cdot10^7 L^2)$, since $P\le3H$ and $L^4>6\cdot10^7$. With the logarithmic parameter $k$ and $B=\max(r,s)+3k+6$, we have $B<2H$ by~\eqref{eq:effective-scale}. Hence
\[
 4kB<24LH<d
\]
since $L^3>48\cdot10^7$. The estimates of Corollary~\ref{cor:comparable-arcs-explicit}, prior to its relative-prime-gap step, give $J-2k\ge kB$ and far intervals of length at least $7d/16$ under $d\ge\max(3300,4kB)$. These lengths exceed $T/(5\cdot10^7 L^2)>4G_0$, and their upper endpoints are at most $N\le4T$. Thus Lemma~\ref{lem:effective-prime-window} gives four primes in each far range. The simultaneous-arc theorem applies. This proves the classification in both cases.
\end{proof}

\begin{lemma}[Effective cycle dominance in a fork]\label{lem:effective-cycle-dominance}
If $T=m$, $d+r+s\le m/2^{31}$ and $\log T\ge20000$, the conclusion of Theorem~\ref{thm:cycle-dominant-fork} holds.
\end{lemma}
\begin{proof}
Use its proof with $k=2\lceil3\sqrt N\rceil\le13\sqrt T$. The bridge interval $[m/2^{30},m/100]$ contains at least twenty powers of two (its ratio exceeds $2^{23}$). Its length exceeds $m/200>20G_0$, so it also contains twenty odd primes by Lemma~\ref{lem:effective-prime-window}. For an odd bridge at the exceptional outer arm core its length exceeds $H/1000$, so use Lemma~\ref{lem:effective-two-factor} instead. The reserve $u$ is positive and less than $m/100$ as in the original argument.

The paired halves have lengths at least $m/4-m/200-26$, because the two arc lengths are at least $m/2-2$, at most $u+v\le m/100+47$ edges are reserved on either arc, and halving loses less than one. The fixed-tuple window has length at least this lower bound minus $1+4k$. Intersecting over all reserve choices and raising the lower endpoint past $\sqrt N$ gives common length
\[
 \frac m4-\frac m{200}-27-4k-4(m/100+38)-\sqrt N-1
 >\frac m6
\]
by~\eqref{eq:effective-scale}. These windows contain quartets of primes exceeding $\sqrt N$ by Lemma~\ref{lem:effective-prime-window}, and the original weak-value and affine selection works. In the exceptional outer case all ordinary actual windows exceed $m/6>H/1000$, enabling the effective two-factor jumps. An exceptional odd exterior tip of $W$ has core order at most $48$ and adjacent half length greater than $m/5>49+6k$. The dyadic jump therefore works. The remaining steps are precisely the exact coprimality and parity arguments of the original construction.
\end{proof}

\subsection{The numerical order bound}
\begin{theorem}[Explicit absolute order cutoff]\label{thm:explicit-global-two-leaf}
Every connected unicyclic graph $G$ with exactly two leaves and
\[
 \boxed{|V(G)|\ge10^{8700}}
\]
is uniformly prime if and only if $\alpha(G)\ge\lceil |V(G)|/2\rceil$.
\end{theorem}
\begin{proof}
Since $N\le4T$ and $\log10>2.3$, the order hypothesis gives $\log T\ge8700\log10-\log4>20000$. Assume admissibility and order $r\le s$.

For cycle--stem size $D\le2H$, the fixed-size reduction of Theorem~\ref{thm:finite-reduction-two-leaf} gives $B(D)=\max(3302,16(D+2)+2)<33H$ and $S(D)=64(D+B(D))<2240H<T$. Consequently an admissible graph in this regime with $s=T$ is uniformly prime.

For common roots, if $m,s\ge H$, the effective one-short-arm regime applies. If $s<H$, then $m=T$, and $M=r+s+1\le3H$. The bound
\[
 3\cdot10^5 M\log^2(2M)\le3.6\cdot10^6 H(\log T)^2<T-1
\]
gives Corollary~\ref{cor:long-cycle-common-root}. Otherwise $m<H$, $s\ge H$, and $s=T$, so the fixed-size reduction with $D=m$ applies.

For distinct roots write $d\le m-d$. If $m-d,s\ge H$, use effective double absorption. If $m-d<H$, then $D=m<2H$ and $s=T$, so use the fixed-size reduction. If $s<H$, use Lemma~\ref{lem:effective-distinct-cycle}.

For positive-stem forks, if $s\ge H$ and either $m$ or $d$ is at least $H$, use an effective two-long-path regime. If $s\ge H$ but both $m,d<H$, then $D=m+d<2H$ and $s=T$, so use the fixed-size reduction. It remains that both arms are short, $r,s<H$. When $m,d\ge H$, the effective long-cycle-and-stem construction applies. When $m<H$, we have $d=T$ and $D_0=m+r+s+7<4H$. The inequality
\[
 10^4D_0\log(2D_0)<8\cdot10^4H\log T<T-1
\]
gives the stem cutoff of Corollary~\ref{cor:sharper-stem-cutoff}. Finally when $d<H$, $m=T$ and $d+r+s<3H\le m/2^{31}$, so apply Lemma~\ref{lem:effective-cycle-dominance}. These cases exhaust the structural forms, and necessity is the independence obstruction.
\end{proof}

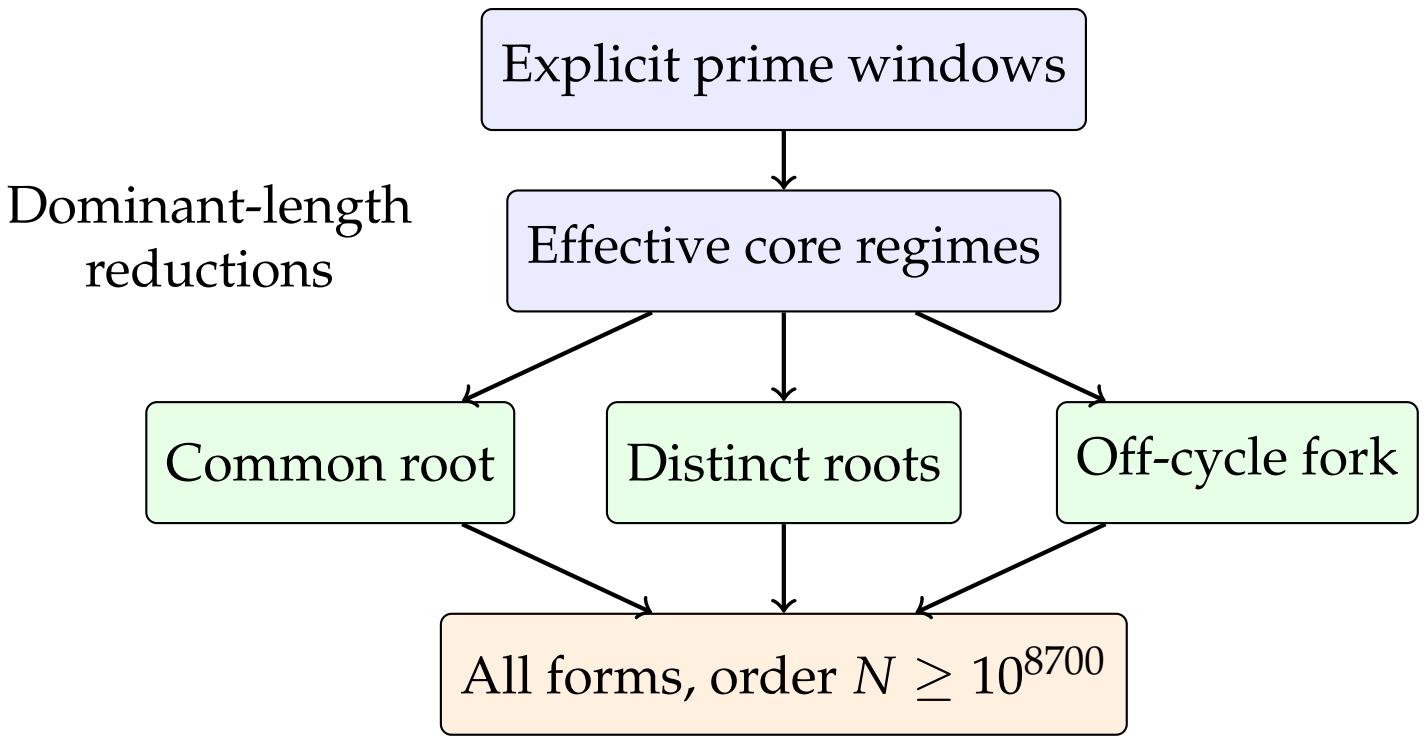
\begin{figure}[htbp]
\centering
\begin{tikzpicture}[font=\small,box/.style={draw,rounded corners=2pt,align=center,minimum height=8mm}]
\node[box,fill=blue!8] (a) at (0,2.1) {Explicit prime windows};
\node[box,fill=blue!8] (b) at (0,.9) {Effective core regimes};
\node[box,fill=green!10] (c) at (-3,-.5) {Common root};
\node[box,fill=green!10] (d) at (0,-.5) {Distinct roots};
\node[box,fill=green!10] (e) at (3,-.5) {Off-cycle fork};
\node[box,fill=orange!12] (f) at (0,-1.9) {All forms, order $N\ge10^{8700}$};
\draw[->,thick] (a)--(b);
\draw[->,thick] (b)--(c);\draw[->,thick] (b)--(d);\draw[->,thick] (b)--(e);
\draw[->,thick] (c)--(f);\draw[->,thick] (d)--(f);\draw[->,thick] (e)--(f);
\node[align=center] at (-3.8,1) {Dominant-length\\reductions};
\end{tikzpicture}
\caption[The numerical classification reduction]{The explicit prime-window and two-factor estimates make all primitive constructions effective. Combining them with dominant-length reductions yields the uniform numerical order cutoff for all three two-leaf forms.}
\label{fig:effective-two-leaf-reduction}
\end{figure}

The proof is unconditional. The bound $10^{8700}$ is an explicit upper bound for a possible maximum counterexample order plus one, not a sharp estimate. Improving it, or covering the remaining finite range by additional structural families, is a separate problem.
\section{Complete even-cycle fork classification}\label{nav:sec:even-cycle-forks}\label{subsec:interior-even-forks}
For a positive-stem fork $F_{m,\ell;r,s}$, put
\[
 t=\ell+r+s,\qquad n=m-1.
\]
Deleting the cycle vertices leaves a tree of order $t$. Its three leg lengths, measured from the branch, are $\ell-1,r,s$; when $\ell=1$ it is a path with the original branch at an internal vertex. Its vertex $w$ formerly adjacent to the cycle is a leaf when $\ell>1$ and the branch when $\ell=1$.

\begin{definition}[Interior-cycle split]\label{def:interior-cycle-split}
An interior-cycle split of a positive-stem fork cuts off the $j$ distal vertices of one external leg of length $L$, where $1\le j<L$. On an interval $[a,a+m+t-1]$, the removed path, the cycle, and the retained external tree use, respectively, the three consecutive blocks
\[
 I_-=[a,a+j-1],\quad
 J=[a+j,a+j+m-1],\quad
 I_+=[a+j+m,a+m+t-1].
\]
The cut edge is restored between the two tree components, and the original edge from $w$ to the cycle is restored.
\end{definition}

\begin{lemma}[A split with a prescribed prime or composite jump]\label{lem:interior-cycle-split}
Let $m\ge4$ be even and $\ell,r,s\ge1$. Suppose a signed interval and a chosen external leg allow an interior-cycle split with $J$ Hamiltonian and
\[
 \gcd(a,m+j)=1.
\]
The fork has a coprime labeling on that interval provided either the cut is on the stem leg, or every label outside $J$ has a coprime neighbor in $J$.
\end{lemma}
\begin{proof}
The removed vertices form a path, labeled consecutively from $a$ at the cut endpoint to $a+j-1$ at its distal leaf. The retained external tree is a path or a tripod with the shortened leg still positive, and its cut endpoint is a leaf. Corollary~\ref{cor:tripod-upg} (or a consecutive path labeling) assigns this leaf the first label $a+j+m$ of $I_+$. The restored cut edge is coprime by the hypothesis on $a$ and $m+j$. All edges of the external tree are now coprime.

If the cut is along the stem, its original attachment vertex $w$ is the distal leaf in $I_-$, with label $a+j-1$. Give the cycle root the label $a+j$. Otherwise the label at $w$ lies outside $J$ and has a coprime neighbor in $J$ by hypothesis. In either case rotate a Hamiltonian cycle of the coprimality graph of $J$ to assign the specified label to the cycle root. Thus all edges are coprime, and the three blocks partition the full interval.
\end{proof}

\begin{lemma}[Coprime access from a central primorial multiple]\label{lem:central-primorial-access}
Let $m\ge6$ be even, and let $[a,a+2m-2]$ be a signed interval with central label $y=a+m-1$ divisible by $Q_m$. For any integer $2\le j\le m-3$, the block
\[
 J=[a+j,a+j+m-1]
\]
is Hamiltonian, and every integer $x$ of the interval outside $J$ has a coprime neighbor in $J$.
\end{lemma}
\begin{proof}
By~\eqref{eq:tadpole-primorial}, $Q_m>2m-1$. Thus $y$ is the only multiple of $Q_m$ in the full interval. Neither endpoint of $J$ is $y$, so the Hamiltonicity criterion in Theorem~\ref{thm:interval-hamiltonicity} applies. Also $J$ contains $y-2,y-1,y+1,y+2$. For $x\notin J$, put $u=x-y$; then $3\le |u|\le m-1$. Let
\[
 z=\begin{cases}
 y+\operatorname{sgn}(u),&y\text{ even},\\
 y+2\operatorname{sgn}(u),&y\text{ odd}.
 \end{cases}
\]
The label $z$ belongs to $J$, is odd, and is coprime to every odd prime below $m$, because $Q_m\mid y$ and $z-y$ is $\pm1$ or $\pm2$. The distance $|x-z|$ is positive and less than $m$. Any common prime divisor of $x,z$ would therefore divide $|x-z|$ and be less than $m$, which is impossible. Hence $\gcd(x,z)=1$.
\end{proof}

\begin{theorem}[The first exceptional external order on an even cycle]\label{thm:even-fork-first-exception}
For every even $m\ge4$ and positive $\ell,r,s$ with
\[
 \ell+r+s=m-1,
\]
the fork $F_{m,\ell;r,s}$ is uniformly prime.
\end{theorem}
\begin{proof}
For $m\le24$ we have $m+\ell\le2m-3\le45$ and use Theorem~\ref{thm:shared-fork-99}; the independence condition always holds for an even-cycle fork by Proposition~\ref{prop:two-leaf-alpha}. Suppose $m\ge26$. The full interval has order $2m-1$. If an end cycle block is Hamiltonian, Theorem~\ref{thm:all-positive-stem-endcycle} applies. Otherwise the two end blocks share the central endpoint $y=a+m-1$. Since $Q_m>2m-1$, there is at most one multiple of $Q_m$ in the interval. Both blocks can fail only if $Q_m\mid y$.

By Nagura's theorem~\cite{Nagura1952}, choose a prime
\[
 m+1<q<\tfrac65(m+1),\qquad j=q-m.
\]
Then $j$ is odd, $j\ge3$, and $j<(m+6)/5$. The longest of the external leg lengths $\ell-1,r,s$ is a positive integer $L\ge(m-2)/3$. Since $(m+6)/5\le(m-2)/3-1$ for $m\ge26$, we have $j<L$, and also $2\le j\le m-3$. The prime $q>m+1$ does not divide $2m-2$, the difference of the two extreme labels. Consequently at least one extreme label is not divisible by $q$. By signed reflection, choose the orientation for which $q\nmid a$; the central multiple of $Q_m$ remains central.

Cut $j$ distal vertices from a longest leg. Lemma~\ref{lem:central-primorial-access} makes the middle block Hamiltonian and supplies coprime access for every exterior label. Lemma~\ref{lem:interior-cycle-split}, with $m+j=q$, now gives a labeling. Undo reflection if it was used. Every starting interval has thus been covered.
\end{proof}

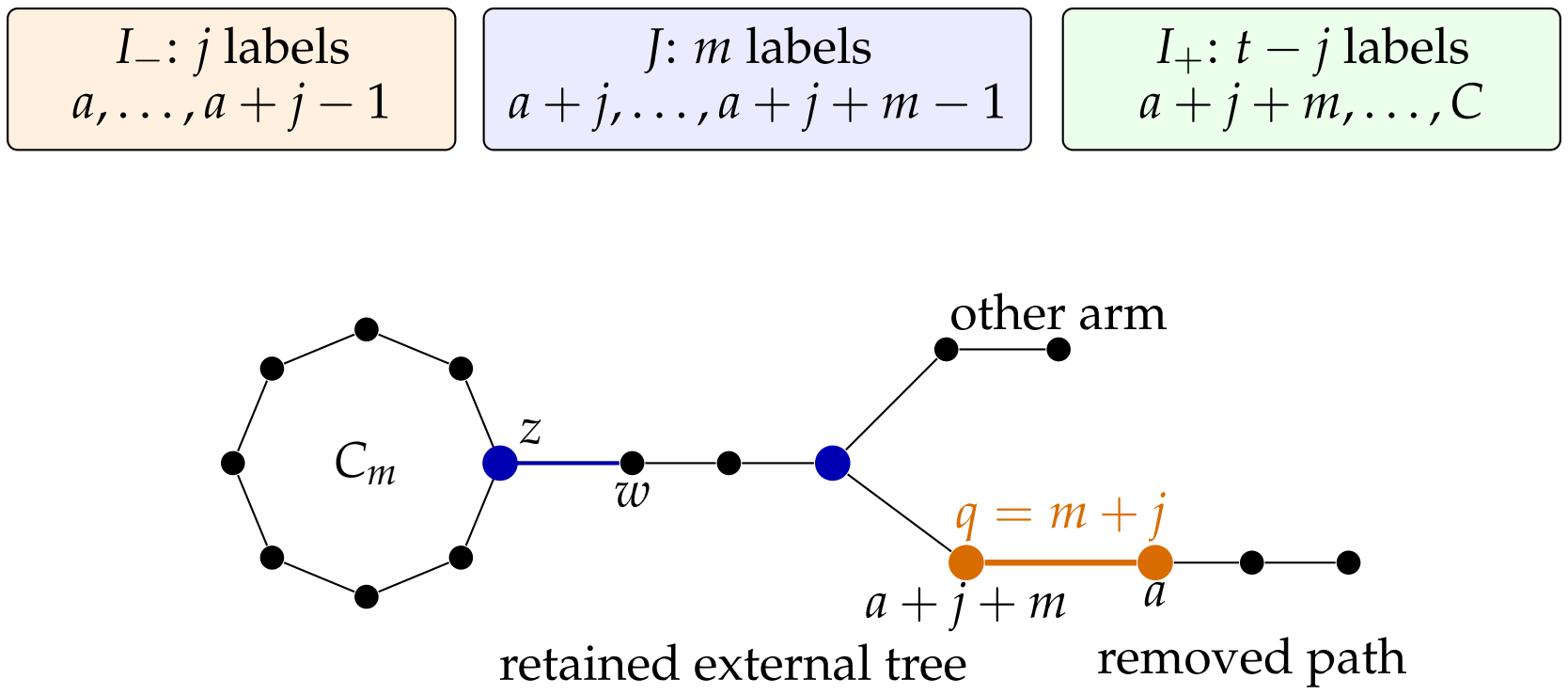
\begin{figure}[!htbp]
\centering
\begin{tikzpicture}[font=\small,vertex/.style={circle,fill=black,inner sep=1.7pt},root/.style={circle,fill=blue!70!black,inner sep=2.5pt},split/.style={circle,fill=orange!85!black,inner sep=2.5pt},markedge/.style={very thick,orange!85!black},box/.style={draw,rounded corners=2pt,minimum height=.65cm,align=center}]
\node[box,fill=orange!12,minimum width=3.15cm,minimum height=.97cm] (l) at (-4.05,2.35) {$I_-$: $j$ labels\\[-1pt] $a,\ldots,a+j-1$};
\node[box,fill=blue!8,minimum width=3.85cm,minimum height=.97cm] (c) at (-.35,2.35) {$J$: $m$ labels\\[-1pt] $a+j,\ldots,a+j+m-1$};
\node[box,fill=green!8,minimum width=3.50cm,minimum height=.97cm] (r) at (3.55,2.35) {$I_+$: $t-j$ labels\\[-1pt] $a+j+m,\ldots,C$};
\foreach \i in {0,...,7}{\node[vertex] (v\i) at ({-3.10+0.94*cos(45*\i)},{-.35+.94*sin(45*\i)}) {};}
\foreach \i in {0,...,6}{\pgfmathtruncatemacro{\k}{\i+1}\draw (v\i)--(v\k);}
\draw (v7)--(v0);
\node[root] at (v0) {};
\node at (-3.1,-.35) {$C_m$};
\node[above right] at (v0) {$z$};
\node[vertex] (w) at (-1.23,-.35) {};
\node[vertex] (mid) at (-.55,-.35) {};
\node[root] (b) at (.18,-.35) {};
\draw[blue!65!black,thick] (v0)--(w);
\draw (w)--(mid)--(b);
\node[below] at (w) {$w$};
\node[vertex] (s1) at (.98,.45) {};
\node[vertex] (s2) at (1.77,.45) {};
\draw (b)--(s1)--(s2);
\node[above] at (s2) {other arm};
\node[split] (u) at (1.12,-1.05) {};
\node[split] (v) at (2.45,-1.05) {};
\node[vertex] (p1) at (3.13,-1.05) {};
\node[vertex] (p2) at (3.81,-1.05) {};
\draw (b)--(u);
\draw[markedge] (u)--node[above] {$q=m+j$} (v);
\draw (v)--(p1)--(p2);
\node[below] at (u) {$a+j+m$};
\node[below] at (v) {$a$};
\node[align=center] at (3.13,-1.75) {removed path};
\node[align=center] at (-.52,-1.75) {retained external tree};
\end{tikzpicture}
\caption[Interior-cycle split of an even-cycle fork]{The interval blocks (with $C=a+m+t-1$) and the graph construction (schematic, not to scale) of Lemma~\ref{lem:interior-cycle-split}. Here a distal segment of an arm is cut off and restored by the orange edge of difference $q=m+j$. In the central-primorial situation the blue cycle attachment edge is coprime irrespective of the label assigned to $w$. The stem or the other arm can instead be cut.}
\label{fig:interior-cycle-even-fork}
\end{figure}

\begin{corollary}[An exponential range of external orders]\label{cor:even-fork-primorial-range}
Let $m\ge6$ be even and $\ell,r,s\ge1$. Then $F_{m,\ell;r,s}$ is uniformly prime whenever
\[
 t<Q_m-(m-1),\qquad t=\ell+r+s .
\]
More generally, for all positive $t$ it is uniformly prime if $t=m-1$ or $t\not\equiv0,\pm(m-1)\pmod{Q_m}$.
\end{corollary}
\begin{proof}
The nonexceptional congruences are covered by Theorem~\ref{thm:all-positive-stem-endcycle} and Corollary~\ref{cor:tadpole-exception-density}; the exact first exception is Theorem~\ref{thm:even-fork-first-exception}. Since $Q_m>2m-1$, the only positive integer less than $Q_m-(m-1)$ in the three exceptional residue classes is $m-1$.
\end{proof}

\begin{theorem}[Linear stem dominance on even cycles]\label{thm:even-fork-linear-stem}
Let $m\ge6$ be even and $\ell,r,s\ge1$. Let $q_m$ be the least power of an odd prime $p<m$, $p\nmid m-1$, satisfying
\[
 m<q_m<Q_m,\qquad q_m\ne 2m-1,
\]
and let $d_m$ be the least power of two strictly greater than $m$. Put
\[
 B_m=2+\max(q_m-m,d_m-m).
\]
These parameters exist, with $B_m\le2m^2+2$ and $B_m=O(m\log m)$. Then $F_{m,\ell;r,s}$ is uniformly prime whenever
\[
 \boxed{\ell\ge\max\{B_m,\ r+s-m+1\}.}
\]
In particular, $\ell\ge\max\{2m^2+2,r+s-m+1\}$ suffices.
\end{theorem}
\begin{proof}
Put $n=m-1$, $t=\ell+r+s$, $Q=Q_m$ and $D=n+t$. For $m=6,8,10$, the choices $9,9,25$, respectively, establish existence of $q_m$. For $m\ge12$, take the least odd prime $p<m$ not dividing $n$; one exists because $Q>n$. The least power of $p$ greater than $m$ is at most $pm<m^2$. If it equals $2m-1$, use the next power, of size less than $2pm<2m^2$. By~\eqref{eq:tadpole-primorial} this power is below $Q$. Hence $q_m<2m^2$ and $B_m\le2m^2+2$. For all sufficiently large $m$, Eberl's bound $\vartheta(x)\ge0.82x$ for $x\ge97$~\cite{Eberl2024} with $x=2\log m<m$ shows that the product of all odd primes at most $x$ is greater than $m-1$. Thus $p\le2\log m$, giving $q_m<2pm=O(m\log m)$ and the claimed order for $B_m$.

Write the full interval as $[a,C]$. As before, a Hamiltonian end block suffices. Suppose both end blocks fail. We show that a signed orientation and an integer $q>m$ can be selected so that
\[
 \gcd(a,q)=1,\qquad j=q-m\le\ell-2,
 \qquad Q\nmid a+j,\quad Q\nmid a+q-1.
\]
These conditions make $J$ Hamiltonian and allow a cut on the stem leg of length $\ell-1$ in Lemma~\ref{lem:interior-cycle-split}.

First suppose an inner endpoint of an end block is divisible by $Q$. Reflect if necessary so that $a+n\equiv0\pmod Q$. Take $q=q_m$. It is coprime to $a\equiv-n\pmod Q$. Since $0<j<Q$ and $j\ne n$, the cycle endpoints have nonzero residues $j-n$ and $j$ modulo $Q$. The bound $\ell\ge B_m$ gives $j\le\ell-2$.

It remains that both outer endpoints are divisible by $Q$. If at least one is odd, orient so that $a$ is odd, and take $q=d_m$. Then $m<q\le2m$, $1\le j\le m$, $j\le\ell-2$ by $\ell\ge B_m$, and $q-1<Q$. Both endpoint residues $j$ and $q-1$ are nonzero, and $q$ is coprime to $a$.

If both outer endpoints are even, then $D$ is a positive even multiple of $Q$. The even integer $D-2$ is coprime to $Q$. It has an odd prime factor $p$ with
\[
 p\not\equiv1,m\pmod Q.
\]
Indeed, if $m$ is not a power of two, residue $m$ is impossible for a prime factor of $D-2$ (some odd prime divisor of $m$ divides $Q$). If every odd prime factor were congruent to one modulo $Q$, then $D-2\equiv-2\pmod{15}$ would be a power of two modulo $15$, impossible. If $m$ is a power of two, then $m\ge8$ and $7\mid Q$. Both forbidden residues $1,m$ are powers of two modulo $7$, whereas $D-2\equiv-2\pmod7$ is not. This proves the asserted existence, including the case that $D-2$ were a power of two.

The odd prime $p$ is greater than $m$, since it is coprime to $Q$, and it does not divide $D$. Hence reflection permits $p\nmid a$. Set $q=p$. Since $D-2$ is even, $q\le(D-2)/2$. It follows that
\[
 j+2=q-m+2\le\frac{t-m+1}{2}\le\ell,
\]
where the last inequality is equivalent to $\ell\ge r+s-m+1$. The endpoint residues $q-m,q-1$ are both nonzero modulo $Q$ by the choice of $p$. This finishes all cases and proves the theorem.
\end{proof}

\begin{corollary}[A finite range of cycle lengths for off-cycle forks]\label{cor:even-fork-cycle-cutoff}
Every even-cycle positive-stem fork with $m\ge20202$ is uniformly prime, with no restriction on the three external path lengths.
\end{corollary}
\begin{proof}
The exact product inequality
\[
 Q_{20200}<10^{8700}\le Q_{20202}
\]
follows by sieving the odd primes below $20202$ and multiplying them; the included program \texttt{verify\_even\_fork\_splits.py} computes both integers and checks these inequalities using exact arithmetic. The product is nondecreasing in $m$. If $t<Q_m-(m-1)$, Corollary~\ref{cor:even-fork-primorial-range} applies. Otherwise $m+t\ge Q_m+1>10^{8700}$, so Theorem~\ref{thm:explicit-global-two-leaf} applies, and Proposition~\ref{prop:two-leaf-alpha} gives the required independence inequality. This covers every $t$. An alternative cutoff requiring no finite prime-product computation is $m\ge24500$: Eberl's bound $\vartheta(x)\ge0.82x$ for $x\ge97$~\cite{Eberl2024} gives $\log Q_m\ge0.82(m-1)-\log2>8700\log10$ in that range.
\end{proof}

\subsection{Removing all stem and cycle-size restrictions}\label{subsec:complete-even-forks}
The arm-size reduction in Theorem~\ref{thm:finite-reduction-two-leaf} supplies an upper bound on the order of any hypothetical counterexample in terms of its cycle--stem size. We use this bound to choose an admissible interior-cycle jump, rather than requiring a comparison between the stem and the individual arms.

\begin{definition}[Admissible jump prime]\label{def:admissible-jump-prime}
For even $m\ge4$ and $L\ge m+1$, put
\[
 \mathcal A_m(L)=\{p:\ p\text{ prime},\ m<p\le L,
                  \ p\not\equiv1,m\pmod{Q_m}\},
 \qquad P_m(L)=\prod_{p\in\mathcal A_m(L)}p .
\]
We call members of $\mathcal A_m(L)$ admissible jump primes. If the initial label $a$ is divisible by $Q_m$, such a prime $p$ makes both endpoints of the cycle block $[a+p-m,a+p-1]$ nonzero modulo $Q_m$.
\end{definition}

\begin{lemma}[A prime-product bound for the small even cycles]\label{lem:small-even-fork-prime-product}
For every even $m$ with $4\le m\le22$ and every integer $L\ge98$,
\[
                  P_m(L)>2300(L+2).
\]
\end{lemma}
\begin{proof}
First let $m=4$, so $Q_4=3$ and admissible primes are the primes $p>4$ congruent to two modulo three. The product of the twelve such primes at most $98$ is
\[
 5\cdot11\cdot17\cdot23\cdot29\cdot41\cdot47\cdot53
 \cdot59\cdot71\cdot83\cdot89>2300(10^{14}+2).
\]
This proves the assertion for $98\le L\le10^{14}$.

For every even $6\le m\le22$, the following fifteen primes are admissible:
\[
 23,29,37,41,43,47,53,59,67,71,73,79,83,89,97 .
\]
Indeed their residues modulo $15$ avoid $1,6$ for $m=6$, and for the other indicated values of $m$ they are less than $Q_m$ and greater than $m$. Their product is greater than $2300(10^{18}+2)$. This proves the bound for $98\le L\le10^{18}$ in these cases.

For the remaining values of $L$, suppose, seeking a contradiction, that $P=P_m(L)\le2300(L+2)$. Every prime divisor of $P$ is at least five; hence
\[
           2^{\omega_{\rm p}(P)}\le\sqrt{P}\le\sqrt{2300(L+2)}.
\]
If $m=4$, consider the positive integers $6k-1\le L$ ($k\ge1$). Each is odd and congruent to two modulo three and therefore has a prime factor in $\mathcal A_4(L)$. Since $P$ is coprime to six, the Chinese remainder theorem identifies the divisibility conditions on $6k-1$ by primes dividing $P$ with one shifted coprimality condition on $k$ modulo $P$. There are $\lfloor(L+1)/6\rfloor\ge L/12$ consecutive choices of $k$. For $L\ge10^{14}$ this exceeds $\sqrt{2300(L+2)}$. Kanold's Jacobsthal bound~\cite{Kanold1967} supplies one choice for which $6k-1$ is coprime to $P$, a contradiction.

For even $6\le m\le22$, consider $Q_m k-2\le L$ ($k\ge1$). Each such integer is coprime to $Q_m$ and has an admissible odd prime factor. To see this, when $m$ is not a power of two, an odd prime factor congruent to $m$ modulo $Q_m$ is impossible, since some odd prime divisor of $m$ would divide it. If every odd prime factor were congruent to one modulo $Q_m$, the integer would be a power of two modulo $15$, contradicting $Q_m k-2\equiv-2\pmod{15}$. When $m$ is a power of two, $7\mid Q_m$; if all the odd prime factors had residues $1$ or $m$ modulo $Q_m$, the integer would lie in the subgroup $\{1,2,4\}$ modulo seven, contradicting its residue $-2$.

Thus every one of the $\lfloor(L+2)/Q_m\rfloor$ choices has a prime factor of $P$. But $P$ is coprime to $Q_m$, so again the forbidden residue for each prime corresponds to one common shift by the Chinese remainder theorem. Since $Q_m\le4849845<5\cdot10^6$ and $L\ge10^{18}$, we have
\[
 \left\lfloor\frac{L+2}{Q_m}\right\rfloor
 \ge\frac{L}{10^7}>\sqrt{2300(L+2)}\ge2^{\omega_{\rm p}(P)} .
\]
Kanold's bound supplies a choice of $k$ for which $Q_m k-2$ is coprime to $P$, again a contradiction. The finite prime products in the first part of the proof are checked in the accompanying exact verifier; no enumeration at the large thresholds is needed.
\end{proof}

\begin{lemma}[A short admissible jump from a smooth subtraction]\label{lem:even-fork-smooth-subtraction}
Let $m\ge24$ be even, and let $\Delta$ be a positive even multiple of $Q_m$. Then there exists an admissible prime $p>m$, not dividing $\Delta$, such that
\[
                         p<\frac{\Delta}{1600}.
\]
\end{lemma}
\begin{proof}
Put $S=11\cdot23=253$. The primes $7,11,23$ all divide $Q_m$, and the residues of $2,11,23$ are in the subgroup $H=\{1,2,4\}$ modulo seven. Choose the integer $k$ such that
\[
               2^k\le\Delta/S<2^{k+1}.
\]
As $\Delta\ge Q_{24}=111546435$, we have $k\ge5$. If $\Delta/S<23\cdot2^{k-4}$, set $d=S2^k$; otherwise set $d=S\cdot23\cdot2^{k-4}$. In either case $d$ is divisible by $2S$, $d\le\Delta$, and every prime factor of $d$ is in $\{2,11,23\}$. In fact $d<\Delta$ because $7\mid\Delta$ and $7\nmid d$. The two choices give
\[
 \frac{\Delta}{d}<\max\left(\frac{23}{16},\frac{32}{23}\right)
                  =\frac{23}{16},
 \qquad
 0<\Delta-d<\frac{7\Delta}{23}.
\]
The integer $\Delta-d$ is divisible by $2S$ and has a residue outside $H$ modulo seven, since $d\bmod7\in H$ and $-1\notin H$. Consequently some prime factor $p$ of $\Delta-d$ has residue outside $H$. It cannot divide $d$, and hence does not divide $\Delta$ or $Q_m$. In particular $p>m$. Its residue modulo $Q_m$ is not one; it is not $m$ either, since an odd prime divisor of a non-power-of-two $m$ would divide it, while a power of two belongs to $H$ modulo seven. Thus $p$ is admissible. Since $2S$ is coprime to $p$ and divides $\Delta-d$,
\[
 p\le\frac{\Delta-d}{2S}<\frac{7\Delta}{46\cdot253}
                         <\frac{\Delta}{1600}.
\]
\end{proof}

\begin{theorem}[Complete classification of even-cycle positive-stem forks]\label{thm:even-forks-complete}
For every even $m\ge4$ and all positive integers $\ell,r,s$, the graph $F_{m,\ell;r,s}$ is uniformly prime.
\end{theorem}
\begin{proof}
Suppose there is a counterexample. Put $D=m+\ell$, $t=\ell+r+s$, $N=D+r+s=m+t$, and $\Delta=N-1$. The graph satisfies the independence condition by Proposition~\ref{prop:two-leaf-alpha}. Theorem~\ref{thm:shared-fork-99} gives $D\ge100$, and Theorem~\ref{thm:finite-reduction-two-leaf} gives
\[
 N<65(D+B(D)),\qquad B(D)=\max(3302,16D+34).
\]
In particular $B(D)\le34D$ for $D\ge100$, so $N<2300D$.

Consider any signed orientation of a full interval $[a,C]$ of order $N$. A Hamiltonian end block of length $m$ suffices by Theorem~\ref{thm:all-positive-stem-endcycle}; suppose neither end block is Hamiltonian.

\emph{Small cycles, $4\le m\le22$.} Let $L=D-2\ge98$. Lemma~\ref{lem:small-even-fork-prime-product} shows that the product of the admissible primes at most $L$ exceeds $2300D>\Delta$. Therefore not all these primes divide $\Delta$; choose one, $p$, that does not. If both outer endpoints are divisible by $Q_m$, reflect if necessary so that $p\nmid a$. Then $j=p-m$ satisfies $1\le j\le\ell-2$, the jump $p$ is coprime to $a$, and the endpoints of the interior cycle block avoid divisibility by $Q_m$. A stem cut in Lemma~\ref{lem:interior-cycle-split} labels the fork. For $m=4$ this is the only bad-end case, since $Q_4=3$ and both end blocks fail only when both outer endpoints are divisible by three.

For $6\le m\le22$, if an inner endpoint of an end block is divisible by $Q_m$, the inner-endpoint construction in the proof of Theorem~\ref{thm:even-fork-linear-stem} requires only $\ell\ge B_m$, not its additional comparison with $r+s$. That requirement holds here: for $m=6,8,10,12,14,16,18,20,22$ respectively, allowed odd prime powers are $9,9,25,25,25,49,25,25,25$. Together with the next powers of two these give $B_m\le35$, while $\ell=D-m\ge78$. If neither inner endpoint is a multiple, then both outer endpoints must be multiples, as treated above. This covers every interval for the small cycle lengths.

\emph{Large cycles, $m\ge24$.} Corollary~\ref{cor:even-fork-primorial-range} implies $t\ge Q_m-(m-1)$ in a counterexample, so $N\ge Q_m+1$. We have
\[
                         Q_m>10^4m^2\qquad(m\ge24).
\]
Indeed $Q_{24}=111546435>4\cdot10^4\cdot24^2$, and Bertrand's postulate yields $Q_{2M}>4Q_M$ for $M\ge24$. Take the largest $M=24\cdot2^i\le m$ and use $m<2M$. In particular $N\ge Q_{24}+1>65(204+3302)$; hence $D\ge205$, so $B(D)=16D+34$ in the preceding order bound. It follows that
\[
                     \ell>\frac{N}{1105}-m-2>2m^2+2\ge B_m.
\]
As in the small-cycle case, the inner-endpoint construction of Theorem~\ref{thm:even-fork-linear-stem} now applies whenever an inner endpoint is bad. If both outer endpoints are multiples of $Q_m$ and one is odd, the dyadic part of that proof also uses only $\ell\ge B_m$.

It remains that both outer endpoints are even multiples of $Q_m$. Then $\Delta$ is a positive even multiple of $Q_m$, so Lemma~\ref{lem:even-fork-smooth-subtraction} supplies an admissible prime $p$ not dividing $\Delta$, with $p<\Delta/1600$. Since $N\ge Q_{24}+1$, we have
\[
 p<\frac{N}{1600}<\frac{N}{1105}-4<D-2.
\]
Orient by signed reflection so that $p\nmid a$. Thus $j=p-m\ge1$ and $j\le\ell-2$, and the endpoints $a+j,a+p-1$ of the interior cycle block have nonzero residues modulo $Q_m$ by admissibility. Lemma~\ref{lem:interior-cycle-split} supplies the desired labeling.

Every interval for every hypothetical counterexample has now been labeled, a contradiction. The theorem uses the explicit finite reduction at each cycle--stem size, not the much larger absolute order cutoff.
\end{proof}

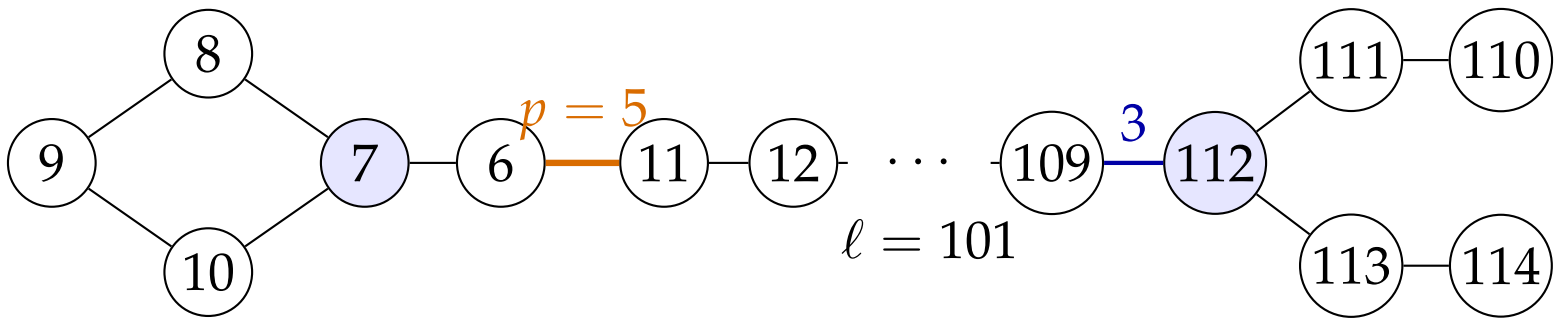
\begin{figure}[!htbp]
\centering
\begin{tikzpicture}[font=\small,v/.style={circle,draw,fill=white,minimum size=5.8mm,inner sep=1pt},x=.9cm,y=.85cm]
\node[v,fill=blue!10] (c0) at (0,0) {7};
\node[v] (c1) at (-1.15,.85) {8};
\node[v] (c2) at (-2.30,0) {9};
\node[v] (c3) at (-1.15,-.85) {10};
\draw (c0)--(c1)--(c2)--(c3)--(c0);
\node[v] (w) at (1.0,0) {6};
\node[v] (a) at (2.2,0) {11};
\node[v] (b) at (3.15,0) {12};
\node at (4.1,0) {$\cdots$};
\node[v] (e) at (5.05,0) {109};
\node[v,fill=blue!10] (f) at (6.25,0) {112};
\draw (c0)--(w);
\draw[orange!85!black,very thick] (w)--node[above] {$p=5$} (a);
\draw (a)--(b)--(3.55,0) (4.6,0)--(e);
\draw[blue!65!black,thick] (e)--node[above] {$3$} (f);
\node[v] (r1) at (7.25,.8) {111};
\node[v] (r2) at (8.35,.8) {110};
\node[v] (s1) at (7.25,-.8) {113};
\node[v] (s2) at (8.35,-.8) {114};
\draw (f)--(r1)--(r2) (f)--(s1)--(s2);
\node[below] at (4.15,-.28) {$\ell=101$};
\end{tikzpicture}
\caption[A four-cycle fork with a long stem]{An exact coprime labeling of $F_{4,101;2,2}$ on $[6,114]$. Both extreme labels are even multiples of $Q_4=3$, so both end-cycle blocks fail. The admissible prime $5$ does not divide the span $108$, and the interior square on $7,8,9,10$ leaves one initial stem vertex $6$. The ellipsis denotes the consecutive labels from $12$ to $109$.}
\label{fig:complete-even-fork-four-cycle}
\end{figure}

\begin{corollary}[All positive-stem two-leaf unicyclic graphs]\label{cor:all-positive-stem-forks}
For every $m\ge3$, $\ell\ge1$, and $r,s\ge1$, the fork $F_{m,\ell;r,s}$ is uniformly prime if and only if
\[
            \alpha(F_{m,\ell;r,s})\ge
                  \left\lceil\frac{m+\ell+r+s}{2}\right\rceil.
\]
Equivalently, even cycles are unrestricted; on odd cycles with even stem at least one arm must be odd, and on odd cycles with odd stem the arms must have the same parity.
\end{corollary}
\begin{proof}
Theorem~\ref{thm:even-forks-complete} covers every even cycle and Theorem~\ref{thm:odd-cycle-forks-complete} covers every odd cycle. Proposition~\ref{prop:two-leaf-alpha} gives the equivalent parity conditions and necessity.
\end{proof}

\section{Complete common-root classification}\label{nav:sec:common-root-completion}\label{subsec:even-common-shifts}
We now treat the case $\ell=0$. Let $m\ge6$ be even and put $n=m+1$. On a full interval $[a,C]$ of order $m+r+s$, put
\[
 x=a+r-1,\qquad y=x+n=a+r+m.
\]
The prospective left and right arm blocks are $[a,x]$ and $[y,C]$. The middle cycle block is $J_0=[x+1,y-1]$.

\begin{definition}[Two-boundary access]\label{def:two-boundary-access}
The middle block $J_0$ has two-boundary access if it contains a label $z$ with $\gcd(z,x)=\gcd(z,y)=1$. If $J_0$ is Hamiltonian and has two-boundary access, assigning $z$ to the common root and labeling the two arms consecutively toward the interval extremes gives a coprime labeling of $F_{m,0;r,s}$.
\end{definition}

\begin{lemma}[Repairing a non-Hamiltonian middle block]\label{lem:common-bad-middle}
For even $m\ge6$ and all $r,s\ge1$, if the middle cycle block $J_0$ is not Hamiltonian, the full interval admits a coprime labeling of $F_{m,0;r,s}$.
\end{lemma}
\begin{proof}
Reflect the signed interval and interchange the two arms if needed so that the first label $b=x+1$ of the middle block is divisible by $Q_m$. As $Q_m>2m-1$, no second multiple of $Q_m$ lies within distance $m+1$ of $b$. Shift the cycle block one or two positions to the left. For $j=1$ or $2$ with $j\le r$, use
\[
 J=[b-j,b+m-j-1],\quad
 I_-=[a,b-j-1],\quad
 I_+=[b+m-j,b+m-1].
\]
Here $I_-$ has $r-j$ labels and may be empty. The new cycle block is Hamiltonian, as both endpoints avoid multiples of $Q_m$. Give its common root the label $z=b+1$ if $b$ is even, or $z=b+2$ if $b$ is odd. Then $z$ is odd, belongs to $J$, and is coprime to every odd prime less than $m$. The right arm uses $[b+m,C]$ consecutively. The left arm begins at $b+m-1$, uses the $j$ labels in $I_+$ in decreasing order, and, if $I_-$ is nonempty, continues at $b-j-1$ and decreases to $a$. Both first arm labels $b+m-1,b+m$ are at positive distances less than $m$ from $z$, so their edges to $z$ are coprime.

The only remaining test is the jump from $b+m-j$ to $b-j-1$ when $j<r$; its difference is $n=m+1$. Try $j=1$. If $r=1$ there is no jump. If $n$ is composite, every prime divisor of $n$ is odd and less than $m$, so
\[
 \gcd(b+m-1,n)=\gcd(b-2,n)=1
\]
because $Q_m\mid b$. If the test fails, $n$ must be prime and must divide $b+m-1$. Choose instead $j=2$ (permitted since $r\ge2$). No jump is needed for $r=2$, and otherwise $n$ cannot divide the consecutive label $b+m-2$. Thus the jump is coprime in every case. The three blocks and the original right block use the full interval exactly once.
\end{proof}

\begin{lemma}[One- and two-label shifts]\label{lem:common-boundary-shifts}
Suppose $J_0$ has no two-boundary access. For each $j\in\{1,2\}$ with $j\le s$, the graph $F_{m,0;r,s}$ admits a coprime labeling of the full interval if
\[
                 j=s\quad\text{or}\quad\gcd(x+j,m+1)=1.
\]
Likewise, for $j\in\{1,2\}$ with $j\le r$, the sufficient condition is $j=r$ or $\gcd(x-j,m+1)=1$.
\end{lemma}
\begin{proof}
We give the right shift, replacing $J_0$ by
\[
 J_j=[x+j+1,y+j-1].
\]
The left arm is labeled consecutively from $x$ towards $a$. The right arm first traverses $x+1,\ldots,x+j$, then (if $j<s$) traverses $y+j,\ldots,C$. Its only nonconsecutive internal edge has difference $y+j-(x+j)=n$, and the stated condition makes it coprime. It remains to find a common root in $J_j$ coprime to $x$ and $x+1$, and to prove that $J_j$ is Hamiltonian.

First suppose $x$ is even, so $y$ is odd. The odd label $x+1$ is coprime to $x$, and failure of two-boundary access gives $\gcd(x+1,m)>1$. Some odd prime dividing $m$ does not divide $x$. Let $p$ be the least odd prime not dividing $x$; then $3\le p\le m/2$. Put $z=x+p$. It is odd and coprime to $x$. Every prime less than $p$ divides $x$, so none divides $z$; thus $\gcd(z,x+1)=1$. Since $j\le2$, $z$ belongs to $J_j$ and also to $J_0$.

If the lower endpoint $x+j+1$ of $J_j$ were divisible by $Q_m$, then $z$ would differ from it by $p-j-1$. If this is zero, necessarily $p=3,j=2$, contradicting $3\nmid z$. Otherwise it is a positive integer less than $p$. A common prime factor of $z$ and $y$ would be odd and less than $m$, since $y-z=n-p<m$. It would then divide $p-j-1$, hence be less than $p$, which is impossible. This would give two-boundary access in $J_0$. If the upper endpoint is bad, for $j=1$ we have $Q_m\mid y$, and the odd label $y-2$ in $J_0$ is coprime to $y$ by difference two and to $x$ by difference $m-1$ (its residue modulo every odd prime below $m$ is minus two). For $j=2$ we have $Q_m\mid y+1$. The odd label $w=y+1-p$ lies in $J_0$. Its difference from $y$ is $p-1$, and every odd prime dividing this difference is less than $m$ and does not divide $y\equiv-1$. Its difference from $x$ is $m+2-p<m$, so any common odd prime divisor would divide $p$, because $Q_m\mid y+1$. But $p\nmid x$. Thus $w$ also gives two-boundary access, again a contradiction.

Now suppose $x$ is odd, so $y$ is even, and put $u=x+1$. The odd label $x+2$ in $J_0$ is coprime to $x$ by difference two. Failure of two-boundary access implies $\gcd(x+2,m-1)>1$. Some odd prime dividing $m-1$ does not divide $u=x+1$. Let $p$ be the least odd prime not dividing $u$, so $3\le p\le m-1$. Put $z=u+p=x+p+1$. It is odd and belongs to $J_0$ and $J_j$. It is coprime to $u$ by the choice of $p$ and to $x=u-1$ because all prime factors of $p+1$ are less than $p$ and divide $u$. If the lower endpoint $u+j$ were divisible by $Q_m$, any common odd prime divisor of $z$ and $y$ would be less than $m$ (their difference is $m-p$) and would divide $p-j$, a positive integer less than $p$. This is impossible because $z=u+p$ avoids all primes less than $p$. If the upper endpoint $y+j-1$ were divisible by $Q_m$, the odd label $y-1$ would be coprime to $y$ by difference one and to $x$ by difference $m$, since $y-1\equiv-j$ modulo every odd prime below $m$ and $j=1$ or $2$. This also contradicts failure of two-boundary access.

The Hamiltonicity theorem now applies to $J_j$ in both parities. Rotate a Hamiltonian cycle to give the indicated label $z$ to the common root and use the two arm paths described at the beginning of the proof. For the left shift, reflect the signed interval; the former $y$ becomes the negative of the new left boundary label and $\gcd(-y+j,n)=\gcd(x-j,n)$. This proves the other assertion.
\end{proof}

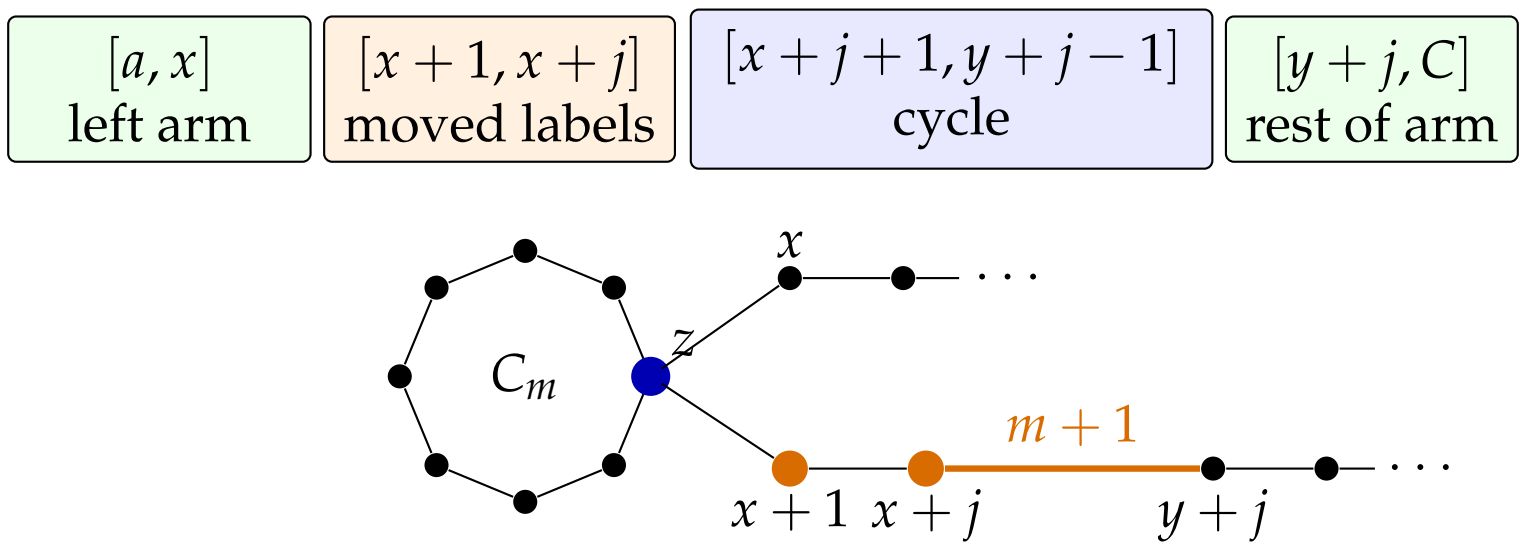
\begin{figure}[!htbp]
\centering
\begin{tikzpicture}[font=\small,v/.style={circle,fill=black,inner sep=1.6pt},rt/.style={circle,fill=blue!70!black,inner sep=2.6pt},moved/.style={circle,fill=orange!85!black,inner sep=2.4pt},blk/.style={draw,rounded corners=1.5pt,align=center,minimum height=.8cm}]
\node[blk,fill=green!8,minimum width=2cm] at (-3.62,2.45) {$[a,x]$\\ left arm};
\node[blk,fill=orange!12,minimum width=2.25cm] at (-1.37,2.45) {$[x+1,x+j]$\\ moved labels};
\node[blk,fill=blue!9,minimum width=3.45cm] at (1.62,2.45) {$[x+j+1,y+j-1]$\\ cycle};
\node[blk,fill=green!8,minimum width=1.9cm] at (4.4,2.45) {$[y+j,C]$\\ rest of arm};
\foreach \i in {0,...,7}{\node[v] (c\i) at ({-1.2+.83*cos(45*\i)},{.55+.83*sin(45*\i)}) {};}
\foreach \i in {0,...,6}{\pgfmathtruncatemacro{\k}{\i+1}\draw (c\i)--(c\k);}
\draw (c7)--(c0);
\node[rt] at (c0) {};
\node[above right] at (c0) {$z$};
\node at (-1.2,.55) {$C_m$};
\node[v] (x) at (.55,1.2) {};
\node[v] (xl) at (1.3,1.2) {};
\node at (2.02,1.2) {$\cdots$};
\draw (c0)--(x)--(xl)--(1.67,1.2);
\node[above] at (x) {$x$};
\node[moved] (u) at (.55,-.06) {};
\node[moved] (u2) at (1.45,-.06) {};
\draw (c0)--(u)--(u2);
\node[below] at (u) {$x+1$};
\node[below] at (u2) {$x+j$};
\node[v] (s) at (3.35,-.06) {};
\node[v] (s2) at (4.1,-.06) {};
\node at (4.75,-.06) {$\cdots$};
\draw[orange!85!black,very thick] (u2)--node[above] {$m+1$} (s);
\draw (s)--(s2)--(4.42,-.06);
\node[below] at (s) {$y+j$};
\end{tikzpicture}
\caption[Shifting the cycle past one or two arm labels]{The right-shift layout of Lemma~\ref{lem:common-boundary-shifts} (shown with $j=2$ and a nonempty remaining arm block). The orange labels are taken from the old cycle interval. Their attachment to $z$ is controlled by the least missing odd prime, and their jump to the rest of the arm uses the fixed difference $m+1$.}
\label{fig:even-common-shift}
\end{figure}

\begin{theorem}[Unbounded families of even common-root graphs]\label{thm:even-common-arithmetic-families}
Let $m\ge4$ be even and $r,s\ge1$. Then $F_{m,0;r,s}$ is uniformly prime under any of the following conditions:
\begin{enumerate}
\item $m$ is a power of two;
\item $m+1$ has at most three distinct prime factors;
\item $\min(r,s)\le2$.
\end{enumerate}
\end{theorem}
\begin{proof}
The small values $m\le99$ are covered by Theorem~\ref{thm:shared-fork-99}. For the others, Lemma~\ref{lem:common-bad-middle} handles non-Hamiltonian middle blocks, so suppose $J_0$ is Hamiltonian. If there is two-boundary access, use Definition~\ref{def:two-boundary-access}. Otherwise Lemma~\ref{lem:common-boundary-shifts} applies.

When $m$ is a power of two, two-boundary access is automatic: choose the odd endpoint of $J_0$, which is at distance one from one arm boundary and distance $m$ from the other. If either arm has length one or two, shift exactly that many labels toward that arm, so there is no crossing jump. This proves items 1 and 3.

For item 2, orient the interval so that $x$ is even and $y=x+n$ is odd; this is possible by signed reflection. Suppose both arms have length at least three and all four shifts fail their jump tests. Then each of $x-2,x-1,x+1,x+2$ has a prime divisor of $n$ that does not divide $x$. A prime at least five covers at most one of these four offsets, and three covers at most two. Hence at least three distinct prime divisors of $n$ do not divide $x$. If three is not among them, at least four are required. Under the hypothesis it follows that $3\mid n$ and that every prime divisor of $n$ is coprime to $x$ and to $y$. Take $k=n/3$, an odd integer in $[1,n-1]$. Then $\gcd(x,k)=1$ and $\gcd(y,n-k)=\gcd(y,2n/3)=1$, because $y$ is odd. Consequently $x+k$ gives two-boundary access, a contradiction. This proves the theorem.
\end{proof}

\subsection{A finite arithmetic reduction for the common-root problem}\label{subsec:common-prime-color}
\begin{definition}[Prime-color partition property]\label{def:prime-color-partition}
For an odd integer $h\ge3$, color the odd primes less than $h$ not dividing $h$ red or blue. A permitted partition is an expression $h=k+(h-k)$ with $k$ odd, $1\le k<h$, $\gcd(k,h)=1$, such that all prime factors of $k$ are blue and all odd prime factors of $h-k$ are red. The prime-color partition property holds for $h$ if every such coloring has a permitted partition.
\end{definition}
This is an arithmetic reformulation of two-boundary access when the odd primes dividing the difference of the boundary labels divide both labels. The following finite certificates treat the reduced difference, not the potentially much larger cycle or the graph order.

\begin{lemma}[Finite prime-color partition certificate]\label{lem:prime-color-partition-finite}
The prime-color partition property holds for every odd $3\le h\le901$. Moreover, for every odd $3\le h\le10001$ with $3\nmid h$, every coloring in which three is blue has a permitted partition.
\end{lemma}
\begin{proof}
Use a Boolean variable $X_p$ for each odd prime $p<h$ not dividing $h$, with true meaning red. For each odd $1\le k<h$ coprime to $h$, failure of that partition is expressed by the clause
\[
 \left(\bigvee_{p\mid k}X_p\right)
 \ \vee\ 
 \left(\bigvee_{\substack{p\mid(h-k)\\p\text{ odd}}}\neg X_p\right).
\]
The indices in each disjunction are prime factors. Thus a coloring with no permitted partition exists if and only if the conjunction of these clauses is satisfiable. Empty clauses are permitted and are false. In the second assertion add the unit clause $\neg X_3$.

The exact program \texttt{verify\_even\_common\_roots.py} constructs the clauses by an integer prime-factor sieve. It applies unit propagation: a unit clause fixes its sole literal, satisfied clauses are discarded, and false literals are deleted from the others. A contradiction certifies unsatisfiability. If no unit clause remains, it chooses a variable in a remaining clause and recursively tries its two truth values. These exhaust all possible assignments, so rejection of both branches is a proof of unsatisfiability. The certificate checks every odd $3\le h\le901$ without an extra unit condition, and every odd $3\le h\le10001$ not divisible by three with the prescribed blue prime. In both ranges all tested formulas are unsatisfiable. The algorithm is self-contained and uses no external satisfiability solver.
\end{proof}

\begin{remark}[Why shifts are needed]
The unrestricted prime-color partition property already fails at $h=903=3\cdot7\cdot43$. Color $41,59,73,83,173,211,431$ blue and every other eligible odd prime red. The same exact verifier checks that every odd $k$ coprime to $903$ violates at least one of the two color restrictions. The Chinese remainder theorem gives a positive even $x$ divisible by all red primes and by the primes dividing $903$, with $x\equiv-903\pmod p$ at the blue primes. Then $y=x+903$ is odd, and $[x+1,y-1]$ has no two-boundary access. This is an obstruction to the consecutive middle-cycle layout, not to uniform primality of the graph. The shifts in Lemma~\ref{lem:common-boundary-shifts} repair this case.
\end{remark}

\begin{theorem}[Even common-root cycle lengths through one million]\label{thm:even-common-million}
Every $F_{m,0;r,s}$ with even $4\le m\le1050312$ and arbitrary positive arm lengths $r,s$ is uniformly prime.
\end{theorem}
\begin{proof}
By Theorems~\ref{thm:shared-fork-99} and~\ref{thm:even-common-arithmetic-families} we may assume $m>99$ and $r,s\ge3$. If an interval is not handled by Lemma~\ref{lem:common-bad-middle} or two-boundary access, orient it with $x$ even and $y=x+n$ odd, where $n=m+1$. If one of the four shifts works, Lemma~\ref{lem:common-boundary-shifts} gives a labeling. Otherwise all of $x\pm1,x\pm2$ share a prime factor with $n$.

Write $n=dh$, where $d$ contains the full prime powers of $n$ whose prime bases do not divide $x$, and $h$ contains the other prime powers. Then $\gcd(x,d)=\gcd(y,d)=1$. The four failed jump tests require at least three distinct primes dividing $d$; if three does not divide $d$, at least four distinct primes are required, since primes at least five cannot cover two of the four offsets. Hence
\[
 d\ge105\quad(3\mid d),\qquad
 d\ge5005\quad(3\nmid d).
\]

If $h\ge3$, a permitted partition for an appropriate coloring of $h$ would give two-boundary access in the original middle block. Indeed, every prime dividing $h$ divides both $x$ and $y$. No prime not dividing $h$ can divide both $x$ and $y$: such a prime would divide $n$ and hence be a prime of $d$, which is coprime to $x,y$. Color eligible primes dividing $x$ red and those dividing $y$ blue, extending arbitrarily to the other eligible primes. A permitted partition $h=k'+(h-k')$ gives $k=dk'$ odd with $1\le k<n$, $\gcd(x,k)=1$, and $\gcd(y,n-k)=1$, because $d$ is coprime to the two boundaries. Thus $x+k$ has the required access.

When $3\mid d$, we have $3\nmid h$ and $3\nmid x$, so the coloring may be extended with three blue. Lemma~\ref{lem:prime-color-partition-finite} rules out $h\le10001$, and hence failure would require $h\ge10003$. When $3\nmid d$, the same lemma rules out $h\le901$, so $h\ge903$. These necessary bounds give respectively
\[
 n\ge105\cdot10003=1050315,
 \qquad n\ge5005\cdot903=4519515 .
\]
Both contradict $n=m+1\le1050313$.

Finally suppose $h=1$, so $n=d$ is coprime to the boundaries. If $3\mid d$, take $k=n/3$ as in Theorem~\ref{thm:even-common-arithmetic-families}. Otherwise $n$ has at least four distinct primes at least five. Its least prime divisor $q$ satisfies $q^4\le n<1050315$, hence $q\le901$. Use the prime-color partition property for $q$ to choose an odd $k'$ with $1\le k'<q$, $\gcd(x,k')=\gcd(y,q-k')=1$, and put $k=(n/q)k'$. The coloring argument is valid since no prime dividing $n$ divides the boundaries, and no proper positive summand of $q$ is divisible by $q$. Again $x+k$ gives two-boundary access. This rules out the final case and proves the theorem.
\end{proof}

\subsection{Complete classification by overlapping Hamiltonian intervals}\label{subsec:common-overlap}
The middle-block method need not succeed for every translation. A different placement treats the path formed by the two arms as a whole instead of labeling the arms separately. Let $M=r+s+1$ and $N=m+M-1$.

\begin{definition}[Overlapping Hamiltonian layout]\label{def:overlapping-hamiltonian}
An overlapping Hamiltonian layout for $F_{m,0;r,s}$ is a pair of consecutive integer intervals of orders $m$ and $M=r+s+1$, having exactly one common label and union equal to the full labeling interval, with both coprimality graphs Hamiltonian. The common label is assigned to the common root.
\end{definition}

\begin{figure}[!htbp]
\centering
\begin{tikzpicture}[font=\small,dot/.style={circle,fill=black,inner sep=1.7pt},root/.style={circle,fill=blue!70!black,inner sep=2.8pt}]
\draw[fill=green!10,rounded corners=1pt] (-4.5,1.5) rectangle (.12,2.35);
\draw[fill=blue!10,rounded corners=1pt] (-.12,1.5) rectangle (4.5,2.35);
\draw[fill=orange!34] (-.12,1.5) rectangle (.12,2.35);
\node at (-2.3,2.03) {path block, $M$ labels};
\node at (2.3,2.03) {cycle block, $m$ labels};
\node[below] at (-4.5,1.5) {$a$};
\node[below] at (0,1.5) {$b$};
\node[below] at (4.5,1.5) {$C$};
\node[root] (z) at (0,0) {};
\node[above left] at (z) {$b$};
\draw[green!45!black,thick] (z)--(-.85,.6)--(-1.65,.6)--(-2.12,.6);
\draw[green!45!black,thick] (z)--(-.85,-.6)--(-1.65,-.6)--(-2.12,-.6);
\foreach \p in {(-.85,.6),(-1.65,.6),(-.85,-.6),(-1.65,-.6)}{\node[dot] at \p {};}
\node at (-2.42,.6) {$\cdots$};\node at (-2.42,-.6) {$\cdots$};
\node[left] at (-2.75,.6) {$r$};\node[left] at (-2.75,-.6) {$s$};
\foreach \i in {0,...,6}{\node[dot] (v\i) at ({1.05+1.05*cos(225+45*\i)},{1.05*sin(225+45*\i)}) {};}
\draw[blue!65!black,thick] (z)--(v0)--(v1)--(v2)--(v3)--(v4)--(v5)--(v6)--(z);
\node at (1.08,0) {$C_m$};
\end{tikzpicture}
\caption[Overlapping Hamiltonian intervals at a common root]{The path interval and the cycle interval overlap in one label $b$. Open the first Hamiltonian cycle so that $b$ lies at the prescribed position on the path, and rotate the other cycle to the same root.}
\label{fig:common-overlap}
\end{figure}
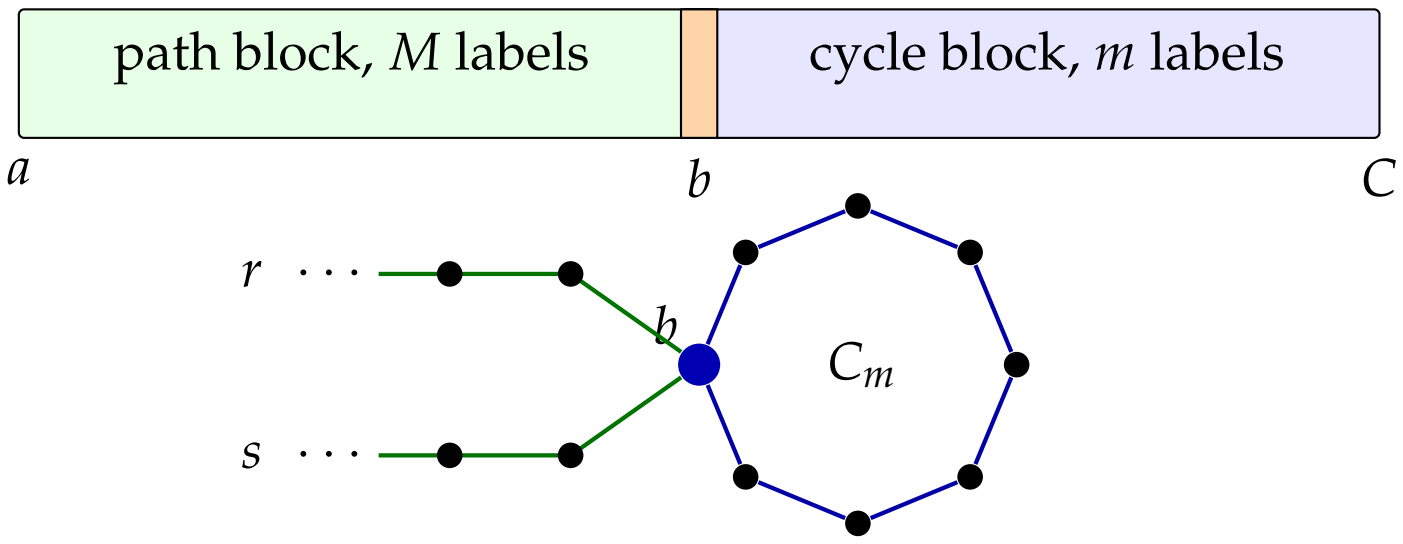

Such a layout always gives a labeling of the graph. In the interval of order $M$, open a Hamiltonian cycle so its common label occurs at position $r$ (counting from zero); its two path segments then have precisely $r$ and $s$ edges. In the interval of order $m$, rotate the Hamiltonian cycle to begin at the same label. Only this one vertex is shared. Figure~\ref{fig:common-overlap} displays the construction. This observation does not depend on the parity of the common label.

\begin{lemma}[Access from a primorial reference label]\label{lem:common-primorial-access}
Let $m\ge 1050314$ be even, $y=x+m+1$, and let $b$ be an integer divisible by $Q_m$. Suppose
\[
                 \max(|x-b|,|y-b|)\le18m.
\]
Then the middle block $[x+1,y-1]$ has two-boundary access.
\end{lemma}
\begin{proof}
If $b\in[x,y]$, select an odd label $z\in[x+1,y-1]$ with $z-b\in\{-2,-1,1,2\}$. Such a selection is always possible: if $b$ is even use a step of size one, and if $b$ is odd use a step of size two towards the interior of the middle block. Every odd prime less than $m$ divides $b$ and hence does not divide $z$. Any common prime factor of $z$ and either boundary divides a positive difference at most $m$; because $m$ is even and $z$ odd, this prime is odd and strictly less than $m$. This is impossible.

Suppose instead that $b$ lies outside $[x,y]$. The magnitudes of the offsets from $b$ in the middle block form $[L,L+m-1]$, with $L\ge2$ and $L+m-1\le18m$. Set $e=1$ if $b$ is even and $e=2$ if $b$ is odd, and put $X=(L+m/2)/e$. Then $X\ge m/4>3300$, $X>\sqrt{18m}$, and $X\le18m/e$. Three successive applications of Lemma~\ref{lem:explicit-small-relative-prime} supply distinct odd primes $q_1,q_2,q_3$ in
\[
 (X,(126/125)^3X]\subseteq [L/e,(L+m-1)/e].
\]
Indeed $(126/125)^3<1+1/40$, so the upper end is less than
$X+18m/(40e)<(L+m-1)/e$.
Each of the nonzero integers $x-b,y-b$ has magnitude at most $18m$, so at most one of these primes can divide either integer. Choose $q$ among the three dividing neither. The middle block contains the odd label $z=b+eq$ or $b-eq$, according to its side of $b$. If an odd prime $p$ divides $z$ and a boundary, it divides a positive difference at most $m$ and thus $p<m$. Consequently $p\mid b$, so $p\mid eq$ and $p=q$. This would force $q$ to divide the corresponding boundary offset, contradiction. Thus $z$ has two-boundary access.
\end{proof}

\begin{theorem}[Every even-cycle common-root graph]\label{thm:even-common-complete}
For every even $m\ge4$ and arbitrary positive arm lengths $r,s$, the graph $F_{m,0;r,s}$ is uniformly prime.
\end{theorem}
\begin{proof}
Theorem~\ref{thm:even-common-million} covers $m\le1050312$. Suppose $m\ge1050314$, and suppose a counterexample exists. Order the arms $r\le s$, and write $M=r+s+1$, $N=m+M-1$. The even-cycle independence condition holds by Proposition~\ref{prop:two-leaf-alpha}. Theorem~\ref{thm:finite-reduction-two-leaf} gives
\[
 r<16m+34,\qquad N<65(17m+34)<1106m.
\]
Fix a full interval $[a,C]$ admitting no coprime labeling of this graph; signed reflection is allowed.

The estimate $Q_j>j^5$ for even $j\ge32$ was established in the proof of Corollary~\ref{cor:arc-elementary-cutoff}. In particular $Q_m>N-1$. If $M\le300$, then $m-1\ge420(M+42)$, so Corollary~\ref{cor:arc-elementary-cutoff} supplies the hypotheses of the two-ended insertion result for a common root, as verified in the proof of Corollary~\ref{cor:long-cycle-common-root}. This is impossible. If $M\ge301$ is even and $Q_M\le N-1=m+M-2$, then
\[
 m-1\ge Q_M-M+1>M^5-M\ge 3\cdot10^5 M^2
 \ge3\cdot10^5 M(\log(2M))^2.
\]
Here $M^3>300001$, and $\log(2M)\le\sqrt M$ for $M\ge301$. The same common-root insertion corollary again gives a labeling. Therefore when $M$ is even, both $Q_M$ and $Q_m$ exceed $N-1$.

We treat the two parities of the path order. If $M$ is odd, the full order $N$ is even; orient the interval to start odd. Use the path block $[a,b]$ with $b=a+M-1$ and cycle block $[b,C]$. The odd-start path block is Hamiltonian. If the cycle block is Hamiltonian, Definition~\ref{def:overlapping-hamiltonian} gives the labeling. Otherwise the Hamiltonicity criterion implies that at least one of $b,C$ is divisible by $Q_m$.

If $M$ is even, consider both placements
\[
 \begin{array}{c|cc}
 &\text{path block}&\text{cycle block}\\\hline
 \mathrm{I}&[a,b]&[b,C]\\
 \mathrm{II}&[c,C]&[a,c]
 \end{array}
 \qquad b=a+M-1,\quad c=a+m-1 .
\]
All four intervals have even order. Set $Q=\min(Q_M,Q_m)$; it divides both products and exceeds $N-1$. Thus at most one label of the full interval can be an exceptional endpoint of any block. If both layouts fail, this label must be a common element of the endpoint sets $\{a,b,C\}$ and $\{a,c,C\}$. If it is $a$, layout II can fail there only through the cycle block, so $Q_m\mid a$. If it is $C$, layout I likewise implies $Q_m\mid C$. Otherwise it is $b=c$, in which case $M=m$ and the products coincide, so $Q_m\mid b$. Therefore in every case of unsuccessful layouts there exists a reference label divisible by $Q_m$, either an extreme of the full interval or $b=a+M-1$.

It remains to exploit this reference label. If it is an extreme, reflect if necessary to place it at $a$. Set the left arm to have the shorter length $r$, so that $x=a+r-1$ and $y=a+r+m$. Then both boundary offsets from $a$ have magnitude at most $r+m<18m$. If instead the reference label is $b=a+M-1$, place the longer arm of length $s$ at the left, so that $x=a+s-1$, $y=x+m+1$. Since $M=r+s+1$, the offsets are
\[
                   x-b=-r-1,\qquad y-b=m-r,
\]
and both have magnitude less than $18m$. In either case the middle cycle block, if non-Hamiltonian, is repaired by Lemma~\ref{lem:common-bad-middle}. If Hamiltonian, Lemma~\ref{lem:common-primorial-access} supplies two-boundary access and hence the labeling by Definition~\ref{def:two-boundary-access}. This contradiction excludes every counterexample.
\end{proof}

\begin{corollary}[Complete common-root and fork classification]\label{cor:all-common-and-stem}
For every $m\ge3$, $\ell\ge0$ and $r,s\ge1$, the graph $F_{m,\ell;r,s}$ is uniformly prime if and only if
\[
             \alpha(F_{m,\ell;r,s})\ge
             \left\lceil\frac{m+\ell+r+s}{2}\right\rceil .
\]
In particular, the two-leaf independence criterion is equivalent to its restriction to admissible distinct-root graphs $A_{m,d;r,s}$ alone.
\end{corollary}
\begin{proof}
Theorem~\ref{thm:odd-cycle-forks-complete} handles odd $m$ for every $\ell\ge0$. Corollary~\ref{cor:all-positive-stem-forks} handles even $m$ for $\ell\ge1$, while Theorem~\ref{thm:even-common-complete} handles even $m$ with $\ell=0$. Proposition~\ref{prop:two-leaf-alpha} and the two-leaf structural classification give the stated equivalence.
\end{proof}

\section{Distinct roots: crossed arcs and adjacent-root families}\label{nav:sec:distinct-root-families}\label{subsec:distinct-overlap}
Write $L=m-d$, so the two arcs of $A_{m,d;r,s}$ have lengths $d,L$. The next construction allows both arc lengths to vary independently.

\begin{definition}[Crossed-arc layout]\label{def:crossed-arc-layout}
With the cycle labels in a middle block $[b,c]$ of length $m$ and $c=b+m-1$, a crossed-arc layout is obtained by using the two paths
\[
 b,b+1,\ldots,b+d-1,c,
 \qquad b,b+d,b+d+1,\ldots,c.
\]
The roots are $b,c$, and the arms use the exterior labels consecutively. Interchanging $d,L$ gives the complementary crossed-arc layout.
\end{definition}

For the first path the last edge has difference $L$; for the second path the first edge has difference $d$. Thus these paths form the required cycle exactly when
\[
 \gcd(b,d)=\gcd(c,L)=1.
\]
The complementary layout works if $\gcd(b,L)=\gcd(c,d)=1$. For a full interval starting at $a$, we can also interchange the two arms, making $b=a+r$ or $b=a+s$.

\begin{figure}[!htbp]
\centering
\begin{tikzpicture}[font=\small,v/.style={circle,fill=black,inner sep=1.7pt},rt/.style={circle,fill=blue!70!black,inner sep=2.8pt}]
\node[rt] (b) at (-3,0) {};\node[rt] (c) at (3,0) {};
\node[above left] at (b) {$b$};\node[above right] at (c) {$c$};
\draw (b)--(-2.15,.9)--(-1.2,.9);\node[v] at (-2.15,.9) {};\node[v] (u) at (1.75,.9) {};
\node[above] at (-2.15,.9) {$b+1$};\node[above] at (u) {$b+d-1$};
\node at (0,.9) {$\cdots$};\draw (.5,.9)--(u);
\draw[orange!85!black,very thick] (u)--node[right] {$L$} (c);
\node[v] (w) at (-1.75,-.9) {};\node[below] at (w) {$b+d$};
\draw[orange!85!black,very thick] (b)--node[left] {$d$} (w);
\draw (w)--(-.5,-.9);\node at (0,-.9) {$\cdots$};
\node[v] (v) at (2.15,-.9) {};\draw (.65,-.9)--(v)--(c);
\node[below] at (v) {$c-1$};
\draw (b)--(-3.65,0)--(-4.3,0);\node[v] at (-3.65,0) {};\node[left] at (-4.35,0) {$\cdots$};
\node[below] at (-3.65,0) {$b-1$};
\draw (c)--(3.65,0)--(4.3,0);\node[v] at (3.65,0) {};\node[right] at (4.35,0) {$\cdots$};
\node[below] at (3.65,0) {$c+1$};
\end{tikzpicture}
\caption[Crossed arcs with two fixed jump differences]{Crossed-arc layout when $d,L\ge3$. All edges except the two orange edges are consecutive-label edges. The orange edge differences are precisely the two arc lengths $d,L$.}
\label{fig:crossed-arcs}
\end{figure}
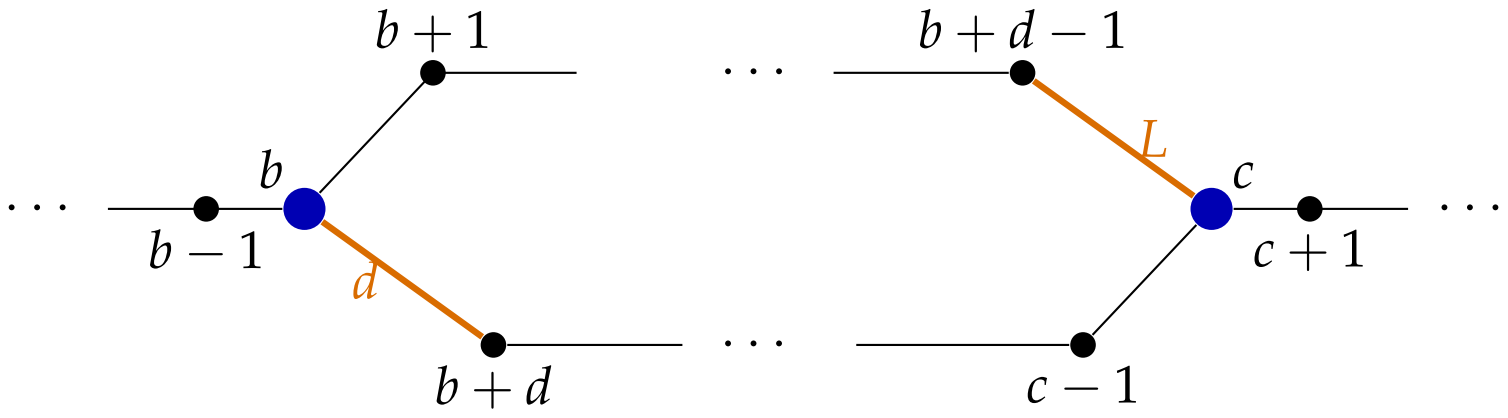

\begin{theorem}[Distinct-root arithmetic families with unbounded arc lengths]\label{thm:crossed-arc-families}
Let $d+L=m$ and $\Delta=s-r$, with $1\le d\le L$.
\begin{enumerate}
\item If $d,L$ are positive powers of a common odd prime $p$, then $A_{m,d;r,s}$ is uniformly prime whenever $\Delta\not\equiv0,\pm1\pmod p$.
\item If $d,L$ are positive powers of distinct odd primes $p,q$, neither dividing $m-1$, then $A_{m,d;r,s}$ is uniformly prime whenever $\Delta\not\equiv0,\pm(m-1)\pmod{pq}$.
\item If $d,L$ are positive powers of distinct odd primes $p,q$ and exactly one of them, say $p$, divides $m-1$, then $A_{m,d;r,s}$ is uniformly prime whenever $p\nmid\Delta$.
\item If one arc length is $2^h$, $h\ge1$, and the other is $q^k$, $k\ge1$, for an odd prime $q\nmid(2^h-1)$, then $A_{m,d;r,s}$ is uniformly prime for all arms of opposite parities.
\end{enumerate}
\end{theorem}
\begin{proof}
In item 1 the first and complementary layouts have the same jump tests. Both fail only when $b\equiv0$ or $1\pmod p$, since $m\equiv0\pmod p$. The two middle starts $a+r,a+s$ differ by $\Delta$, and under the hypothesis they cannot both be in those two residue classes.

For items 2 and 3, a fixed middle start fails in both crossed-arc layouts precisely when
\[
  (p\mid b\ \text{or}\ q\mid c)
  \quad\text{and}\quad
  (q\mid b\ \text{or}\ p\mid c).
\]
Expanding this expression gives four possibilities: $pq\mid b$, $pq\mid c$, $p\mid b,c$, or $q\mid b,c$. If neither prime divides $m-1$, only the first two remain. The bad starts modulo $pq$ are then $0,-(m-1)$, and the stated condition on $\Delta$ precludes failure at both starts. If exactly $p$ divides $m-1$, the bad starts are precisely those divisible by $p$: the first two possibilities imply $p\mid b$, and the other prime cannot divide both endpoints. Again the condition on $\Delta$ ensures one successful start.

In item 4 the cycle order $m$ is odd. Since the arms have opposite parities, choose their order so that $b=a+r$ or $a+s$ is odd; then $c$ is also odd. The dyadic jump succeeds at either endpoint. The other jump succeeds at least at one endpoint, since $c-b=m-1\equiv2^h-1\not\equiv0\pmod q$. Choose the corresponding crossed-arc layout.
\end{proof}

\subsection{Adjacent roots on even cycles: middle-block repair}\label{subsec:adjacent-middle-repair}
For $d=1$ the two roots must form an edge of the coprime cycle. A repair of a bad cycle block can preserve this extra edge requirement.

\begin{lemma}[Adjacent-root repair of a bad middle block]\label{lem:adjacent-bad-middle}
Let $m\ge10$ be even. For every $r,s\ge1$, if the middle cycle block of length $m$ in a full interval fails the Hamiltonicity test, the full interval admits a coprime labeling of $A_{m,1;r,s}$.
\end{lemma}
\begin{proof}
Use signed reflection and interchange the arms if necessary, so the middle block is $[b,b+m-1]$ with $Q_m\mid b$. Write $n=m+1$. Use the left shift of Lemma~\ref{lem:common-bad-middle}: for $j=1$ or $2$ with $j\le r$, the new cycle block is $J=[b-j,b+m-j-1]$. The left arm begins at $b+m-1$, traverses the $j$ transferred labels in decreasing order, and, if $j<r$, jumps to $b-j-1$ and continues to the lower extreme. The right arm begins at $b+m$ and increases to the upper extreme. The jump of difference $n$ is coprime for $j=1$ if $r=1$ or $n$ is composite (all its prime factors are odd and below $m$, and $\gcd(b+m-1,n)=\gcd(b-2,n)=1$). In the remaining case $n$ is prime; try $j=1$, and if it fails use $j=2$, since $r\ge2$ and $n$ cannot divide both consecutive jump labels.

We now require a Hamiltonian cycle of $J$ containing the edge $\{b+1,b+2\}$. Use the first four labels $[b-j,b-j+3]$ as a consecutive path. The remaining even block $K=[b-j+4,b+m-j-1]$ has length $m-4\ge6$. Both endpoints are nonzero offsets from $b$ of magnitude at most $m-2$, and $Q_{m-4}\mid b$, $Q_{m-4}>m-2$. Thus $K$ is Hamiltonian. By Theorem~\ref{thm:special-even-cycle}, it has a Hamiltonian path with endpoints its first two labels. Join the last label of the four-label path to the first label of $K$ consecutively, and join the second label of $K$ to $b-j$ by difference five. The latter edge is coprime because $5\mid b$ and $j=1,2$. The resulting cycle contains the required edge: for $j=1$ it is in the four-label path, and for $j=2$ it is the consecutive joining edge.

Assign $b+2$ to the root of the left arm and $b+1$ to the root of the right arm. Their respective differences to the arm starts $b+m-1,b+m$ are $m-3,m-1$, both odd and less than $m$. Both root labels avoid every odd prime below $m$, so the two boundary edges are coprime. The cycle and arms exhaust the original interval without repetition.
\end{proof}

\begin{theorem}[Adjacent roots and the prime factors of $m-1$]\label{thm:adjacent-two-primes}
For every even $m\ge4$ such that $m-1$ has at most two distinct prime factors, $A_{m,1;r,s}$ is uniformly prime for arbitrary positive $r,s$.
\end{theorem}
\begin{proof}
Theorem~\ref{thm:parity-terminal} handles $m\le12$. For larger $m$, Lemma~\ref{lem:adjacent-bad-middle} handles a non-Hamiltonian middle block. Suppose instead that $[b,c]$, $c=b+m-1$, is Hamiltonian. If $\gcd(b,m-1)=1$, the consecutive cyclic order has adjacent roots $b,c$ and both arm attachments are consecutive. If $\gcd(b+1,m-1)=1$, use a special Hamiltonian cycle containing the boundary edge $\{b,b+1\}$; attach the left arm at $b$ and the right at $b+1$. Their attachment differences are one and $m-1$. If $\gcd(b-1,m-1)=1$, use the upper boundary edge $\{c-1,c\}$ analogously, since $c-1\equiv b-1\pmod{m-1}$. Every prime divisor of the odd number $m-1$ divides at most one of the three consecutive integers $b-1,b,b+1$. At most two such primes cannot obstruct all three tests.
\end{proof}

\subsection{Overlapping edges and a two-boundary sieve}\label{subsec:adjacent-overlap-sieve}
\begin{definition}[Overlapping-edge layout]\label{def:overlap-edge-layout}
For $A_{m,1;r,s}$ let $M=r+s+2$. An overlapping-edge layout is a pair of consecutive intervals of orders $m,M$ whose intersection consists of two consecutive labels and whose union is the full interval, such that both coprimality graphs have Hamiltonian cycles containing the common edge.
\end{definition}
Open the Hamiltonian cycle of order $M$ at the edge that positions the common edge between path vertices $r$ and $r+1$, counting from zero. Rotate or reverse to assign the common edge's endpoints to the two roots. This creates the arms and the common edge; retain the cycle of order $m$. The full graph uses the shared two labels exactly once. In particular, when both orders are even and both blocks meet the Hamiltonicity criterion, Theorem~\ref{thm:special-even-cycle} supplies an overlapping-edge layout.

\begin{lemma}[Two-boundary sieve with a central adjacent pair]\label{lem:adjacent-reference-sieve}
Let $m\ge1050314$ be even, and let $y=x+m+1$. Suppose a reference label $b$ in a full interval of length $N<1106m$ satisfies $Q_m\mid b$ and $\max(|x-b|,|y-b|)\le18m$. Assume the full interval has exterior arm blocks ending at $x$ and beginning at $y$. Then the full interval admits a coprime labeling of $A_{m,1;r,s}$.
\end{lemma}
\begin{proof}
A bad middle block $J=[x+1,y-1]$ is handled by Lemma~\ref{lem:adjacent-bad-middle}, so assume $J$ Hamiltonian. If $b=x$, use the boundary edge $\{b+1,b+2\}$ of a special Hamiltonian cycle. The attachment differences to $x,y$ are one and $m-1$; the latter is coprime since $b+2$ avoids all odd primes below $m$. The case $b=y$ follows by signed reflection.

Write $u=x-b$, $v=y-b$, now both nonzero. Consider the central labels
\[
 x+\lceil m/4\rceil\le z\le x+\lfloor3m/4\rfloor,
 \qquad z\equiv x\pmod2.
\]
There are $K\ge m/4-1$ of them. We seek $z$ with
\[
             \gcd(z,y)=\gcd(z+1,x)=1.
\]
The parity conditions are automatic. It suffices to avoid all odd prime divisors of $v$ in $z-b$, and of $u$ in $z+1-b$: any common odd prime of either desired pair has size below $m$ and therefore divides $b$. For each odd prime $p\mid uv$, let $\nu_p\in\{1,2\}$ be the number of $u,v$ it divides. The forbidden residues for $z$ are $b$ modulo $p$ if $p\mid v$, and $b-1$ modulo $p$ if $p\mid u$. They are distinct in the case $\nu_p=2$. After restricting to the required parity, the labels correspond to $K$ consecutive indices and the same number of forbidden residues modulo each odd prime. Exact inclusion-exclusion and the Chinese remainder theorem therefore show that the number of acceptable candidates is at least
\[
 K D-B+1,\qquad
 D=\prod_{\substack{p\mid uv\\p\text{ odd}}}(1-\nu_p/p),
 \quad B=\prod_{\substack{p\mid uv\\p\text{ odd}}}(1+\nu_p).
\]
Indeed each nonempty choice of forbidden residue conditions changes the index count from its expected value by less than one; there are $B-1$ such terms.

For $p\ge23$ and $\nu=1,2$, elementary fourth-power comparisons give
\[
 \frac{1+\nu}{1-\nu/p}\le p^{\nu/4}.
\]
For $p=3,5,7,11,13,17,19$, upper bounds on the ratio of the left side to $p^{\nu/4}$ (valid for either $\nu$) are respectively
\[
 21/4,\quad9/4,\quad8/5,\quad5/4,\quad7/6,\quad21/20,\quad51/50.
\]
Their product is less than $30$. These rational inequalities follow by raising to the fourth power. Since $\prod p^{\nu_p}\le|uv|\le(18m)^2$, we obtain
\[
       B/D\le30\sqrt{18m}<128\sqrt m.
\]
For $m\ge1050314$, $K\ge m/4-1>256\sqrt m$, hence $KD>2B$. If $B\ge4$ this leaves more than four candidates. If $B<4$, there is at most one odd prime in the product, so $D\ge1/3$, $B\le3$, again leaving more than four. Choose an acceptable $z$ avoiding the four values caused by $b\in\{z-2,z,z+1,z+3\}$.

We must ensure the adjacent pair is an edge of the Hamiltonian cycle. Consider either reserving the two consecutive labels $z-1,z$ from the left of the cut, or reserving $z+1,z+2$ from the right. The two remaining even blocks are respectively
\[
 \begin{array}{c|cc}
 &\text{lower block}&\text{upper block}\\\hline
 \mathrm{I}&[x+1,z-2]&[z+1,y-1]\\
 \mathrm{II}&[x+1,z]&[z+3,y-1].
 \end{array}
\]
Every block has length between $m/5$ and $m-2$, using the central range and the parity of $z$. For each even block order $j$, $Q_j>j^5>N-1$ by the estimate in Corollary~\ref{cor:arc-elementary-cutoff}. As $Q_j\mid b$, its only possible multiple in the full interval is $b$. The outer endpoints are not $b$ because the original middle block is Hamiltonian; the inner endpoints avoid $b$ by the choice of $z$. Thus all four blocks have special Hamiltonian cycles. Open each along the boundary edge facing the cut, making a path from one of the two boundary labels to the other. In layout I, connect $z-2$ to $z+1$ through the reserved labels $z-1,z$ in order, and connect $z-3$ to $z+2$ by difference five. In layout II, connect $z$ to $z+3$ through $z+1,z+2$ in order, and connect $z-1$ to $z+4$ by difference five. The two five-jump starting labels differ by two, so at least one jump is coprime. The successful Hamiltonian cycle contains $\{z,z+1\}$ in its consecutive connecting path. Attach the right arm at $z$ and the left arm at $z+1$, using the gcd conditions and the exterior blocks in consecutive order.
\end{proof}

\begin{figure}[!htbp]
\centering
\begin{tikzpicture}[font=\small,v/.style={circle,fill=black,inner sep=1.8pt},rt/.style={circle,fill=blue!70!black,inner sep=2.8pt}]
\draw[fill=green!10,rounded corners=1pt] (-4.5,1.05) rectangle (-1.25,1.8);
\draw[fill=orange!13] (-1.25,1.05) rectangle (.15,1.8);
\draw[fill=blue!10,rounded corners=1pt] (.15,1.05) rectangle (4.5,1.8);
\node at (-2.9,1.43) {lower block};\node at (-.55,1.43) {$z-1,z$};\node at (2.3,1.43) {upper block};
\node[v] (u) at (-3.65,0) {};\node[v] (v) at (-2.55,0) {};
\node[v] (w) at (-1.45,0) {};\node[rt] (z) at (-.35,0) {};
\node[rt] (y) at (.75,0) {};\node[v] (q) at (1.85,0) {};
\draw (v)--(w)--(z)--(y);\draw[orange!85!black,thick] (u) to[bend right=36] node[below] {$5$} (q);
\draw[green!45!black,thick] (u) to[out=150,in=120,looseness=1.6] (v);
\draw[blue!65!black,thick] (y) to[out=30,in=60,looseness=1.6] (q);
\node[below] at (u) {$z-3$};\node[below] at (v) {$z-2$};\node[above] at (w) {$z-1$};
\node[above] at (z) {$z$};\node[above] at (y) {$z+1$};\node[below] at (q) {$z+2$};
\node at (-3.1,.55) {$\cdots$};\node at (1.3,.55) {$\cdots$};
\draw[dashed,blue!70!black] (z)--(-.9,-1.35) node[below] {$y$};
\draw[dashed,blue!70!black] (y)--(1.3,-1.35) node[below] {$x$};
\end{tikzpicture}
\caption[Central adjacent-root splice with two reserved labels]{Layout I of Lemma~\ref{lem:adjacent-reference-sieve}. The two opened Hamiltonian cycles are joined by a consecutive path containing the distinguished edge and a jump of difference five; layout II moves the two reserved labels to the other side. The dashed edges show the two arm attachments at $y$ and $x$.}
\label{fig:adjacent-reference-splice}
\end{figure}
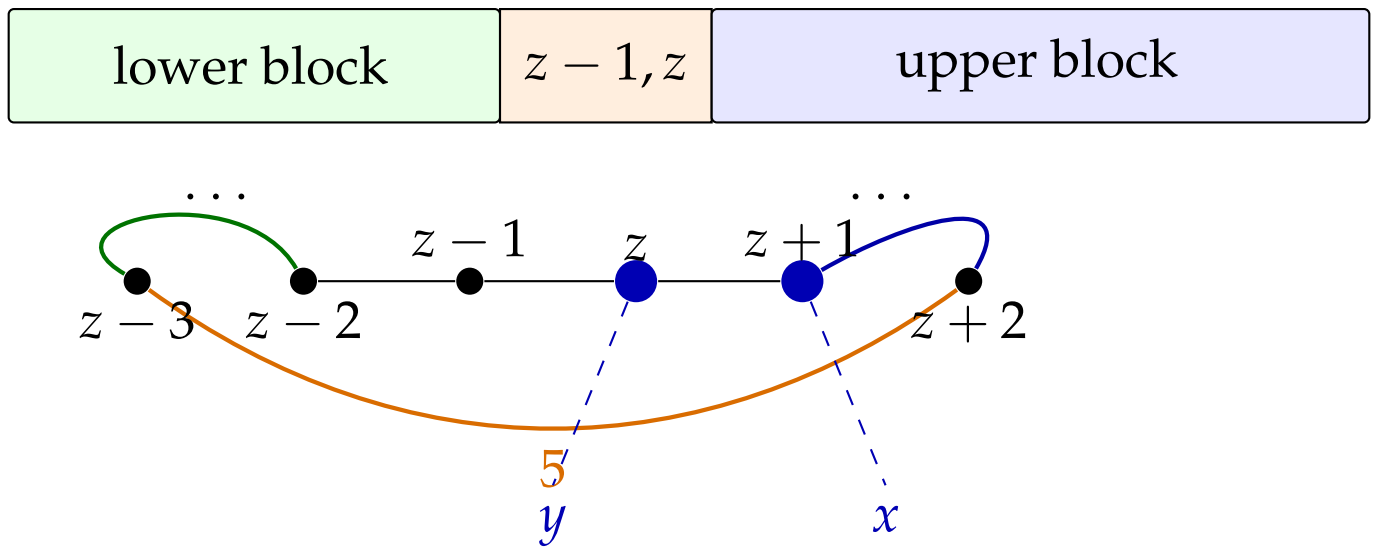

\begin{theorem}[Large even cycles with adjacent roots and equal arm parities]\label{thm:adjacent-large-sameparity}
For every even $m\ge1050314$ and arbitrary positive $r,s$ of the same parity, $A_{m,1;r,s}$ is uniformly prime.
\end{theorem}
\begin{proof}
Suppose a counterexample exists, order $r\le s$, and put $M=r+s+2$, $N=m+M-2$. Here $M$ is even. Proposition~\ref{prop:two-leaf-alpha} and Theorem~\ref{thm:finite-reduction-two-leaf} give $r<16m+34$, $N<1106m$. Fix an interval $[a,C]$ on which the graph is not labelable. In particular $Q_m>N-1$. If $M\le300$, then $m-2\ge420(M+42)$ and the elementary insertion cutoff (Corollary~\ref{cor:arc-elementary-cutoff}) and Theorem~\ref{thm:long-cycle-arc}, with $d=1$, settle the labeling. If $M\ge302$ but $Q_M\le N-1=m+M-3$, then
\[
 m-2\ge Q_M-M+1>M^5-M
 \ge3\cdot10^5M(\log(2M))^2,
\]
using the same inequalities as in Theorem~\ref{thm:even-common-complete}. Again the long-arc theorem applies. Thus $Q_M>N-1$ as well.

Try both overlapping-edge layouts, with $B=a+M-1$ and $C_0=a+m-1$:
\[
\begin{array}{c|cc}
 &\text{path block}&\text{cycle block}\\\hline
 \mathrm{I}&[a,B]&[B-1,C]\\
 \mathrm{II}&[C_0-1,C]&[a,C_0].
\end{array}
\]
Both are of the prescribed orders. If either pair of blocks is Hamiltonian, their special boundary edges supply the labeling. Otherwise at most one exceptional label $b$ can be a bad endpoint of any of the blocks, since $\min(Q_m,Q_M)>N-1$ divides both products. For both layouts to fail, $b$ must lie in the intersection of the two endpoint sets. If $b=a$ or $C$, the failure of the layout in which that extreme belongs to the cycle block implies $Q_m\mid b$. Otherwise the two internal pairs $\{B-1,B\}$ and $\{C_0-1,C_0\}$ intersect. Since $M,m$ are both even, this requires $M=m$ and the two pairs coincide. Again $Q_m\mid b$.

If $b$ is an extreme, reflect to make $b=a$, and put the shorter arm at the left of the prospective middle block. Its boundaries are $x=a+r-1$, $y=a+r+m$, at distances below $18m$ from $b$. If $b=B-1$ or $B$, put the longer arm $s$ to the left. Then $x=a+s-1$, $y=x+m+1$ and their offsets from $B-1=a+r+s$ are $-r-1,m-r$, and from $B$ they are $-r-2,m-r-1$. All magnitudes are less than $18m$. In every case Lemma~\ref{lem:adjacent-reference-sieve} supplies the required labeling, contradiction.
\end{proof}

\subsection{Further even-cycle families from shifts of one or two labels}\label{subsec:adjacent-small-shifts}
The three tests in Theorem~\ref{thm:adjacent-two-primes} may fail when $m-1$ has more prime factors. We now construct alternative adjacent pairs without requiring a primorial reference label.

\begin{lemma}[Shifted adjacent-root access]\label{lem:adjacent-small-shifts}
Let $m$ be even, $y=x+m+1$, and suppose that none of $x,x+1,x+2$ is coprime to $m-1$. For the arm blocks $[a,x]$ and $[y,C]$ of respective lengths $r,s$, consider shifting the cycle to
\[
                     J_j=[x+j+1,y+j-1].
\]
For $j=1$, and also for $j=2$ when $3\nmid x$, there is a coprime labeling of $A_{m,1;r,s}$ on the full interval whenever $j\le s$ and
\[
                 j=s\quad\text{or}\quad \gcd(x+j,m+1)=1.
\]
The reflected condition uses $j\le r$, the jump test $\gcd(x-j,m+1)=1$ or $j=r$, and (for $j=2$) $3\nmid y$.
\end{lemma}
\begin{proof}
Keep the left arm consecutive from $x$ to $a$. The right arm starts at $x+1$, traverses $x+1,\ldots,x+j$, and, if $j<s$, jumps to $y+j$ and continues consecutively to $C$. Its only nonconsecutive edge has difference $m+1$, so the jump condition suffices.

By hypothesis each of $x,x+1,x+2$ has an odd prime factor in common with $m-1$, and their sets of common factors are disjoint. Thus $m-1\ge3\cdot5\cdot7=105$ and $m\ge106$. Every prime factor of $m-1$ is at most $(m-1)/15$. Fix a prime $q_1$ dividing both $x+1$ and $m-1$.

First take $j=1$. Let $p$ be the least odd prime not dividing $x$. The prime factors of $m-1$ shared with $x+1$ and $x+2$ are distinct and at least $p$, so $3p^2\le m-1$. Choose the root pair $x+p-1,x+p$; the first meets the right arm start $x+1$ by difference $p-2$, the second meets the left arm start $x$ by difference $p$. These edges are coprime, since $p\nmid x$ and every odd prime below $p$ divides $x$ and hence does not divide $x+1$.

If $p=3$, the pair is the lower boundary edge of $J_1=[x+2,y]$. Its first label cannot be divisible by $Q_m$, because this would make $x+1$ coprime to $m-1$, contrary to the hypothesis. Its last label is not divisible by $q_1$ (it is congruent to $1$ modulo $q_1$). A special Hamiltonian cycle contains the required edge.

If $p\ge5$, take $q$ to be the least power of three at least $p$, so $p\le q<3p$ and $q<m/2$. Use the first $q-1$ labels of $J_1$ as a consecutive path. This includes both chosen roots, consecutively. The remaining even block $K=[x+q+1,y]$ has length $m-q+1>m/2$; its first label is $1$ modulo three because $3\mid x$, and its last label is $1$ modulo $q_1$. Both $3,q_1$ are less than $|K|$, so $K$ is Hamiltonian. Open its special cycle at its lower boundary edge; join the resulting path to the first consecutive path by one consecutive edge and by the edge from the second label of $K$ to $x+2$. The latter difference is $q$, and $3\nmid x+2$. The resulting cycle retains the chosen adjacent pair.

Now let $j=2$ and $3\nmid x$. If $x\equiv1\pmod3$, use the lower boundary edge $\{x+3,x+4\}$ of $J_2$ and attach these two labels to $x,x+1$, respectively, by difference three. Both attachments are coprime. The lower endpoint is not divisible by three and the upper endpoint $y+1$ is $2$ modulo $q_1$, so $J_2$ is Hamiltonian.

If $x\equiv2\pmod3$, let $p$ be the least odd prime not dividing $x(x+1)$. A prime divisor of $\gcd(x+2,m-1)$ is missing from $x(x+1)$, so $5\le p\le(m-1)/15$. Use roots $x+p,x+p+1$ attached respectively to $x,x+1$ by differences $p$. Take the least power $q$ of three at least $p$, so $q<3p\le(m-1)/5$. As above, the first $q-1$ labels of $J_2=[x+3,y+1]$ contain the chosen edge, and form a consecutive path. The remaining even block $K=[x+q+2,y+1]$ has first endpoint $1$ modulo three and last endpoint $2$ modulo $q_1$, with both primes smaller than $|K|$. Open its special lower boundary edge and join the two paths by a consecutive edge and a jump of difference $q$ from the second label of $K$ to $x+3$. The jump is coprime since $3\nmid x+3$. This proves the right-shift assertions. Signed reflection replaces $x$ by $-y$ and gives the stated left-shift conditions.
\end{proof}

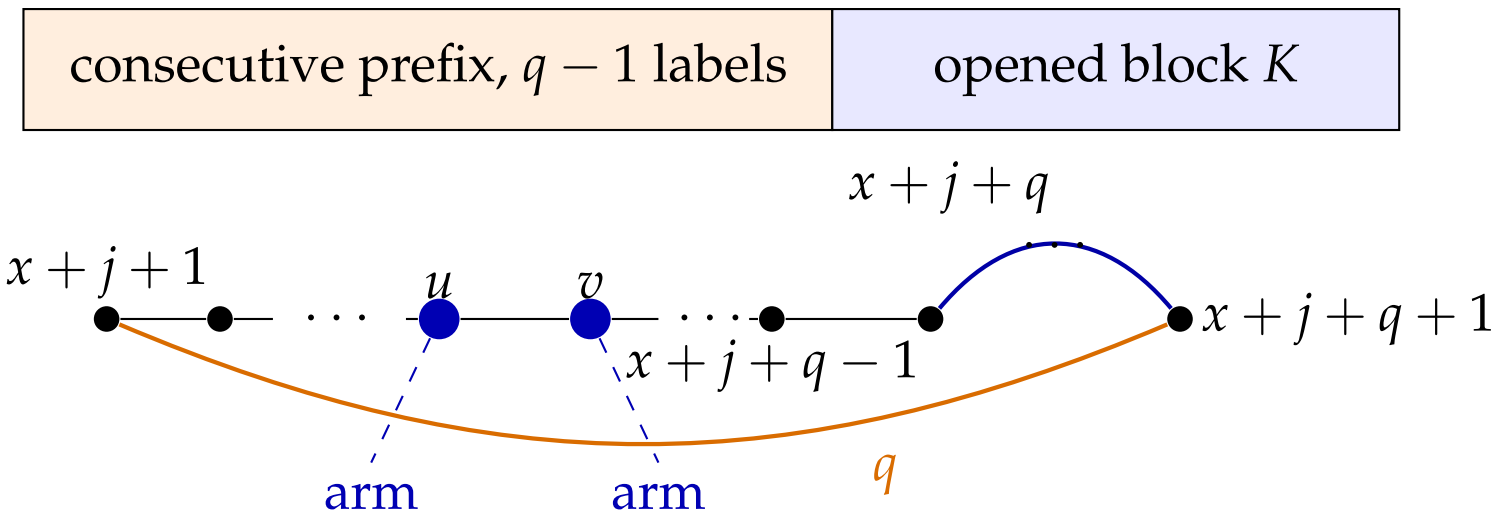
\begin{figure}[!htbp]
\centering
\begin{tikzpicture}[font=\small,v/.style={circle,fill=black,inner sep=1.7pt},root/.style={circle,fill=blue!70!black,inner sep=2.7pt}]
\draw[fill=orange!13] (-4.55,1.25) rectangle (.8,2.05);
\draw[fill=blue!9] (.8,1.25) rectangle (4.55,2.05);
\node at (-1.87,1.65) {consecutive prefix, $q-1$ labels};
\node at (2.68,1.65) {opened block $K$};
\node[v] (A) at (-4,0) {};\node[v] (A1) at (-3.25,0) {};
\node[root] (u) at (-1.8,0) {};\node[root] (v) at (-.8,0) {};
\node[v] (E) at (.4,0) {};\node[v] (w) at (1.45,0) {};\node[v] (z) at (3.1,0) {};
\draw (A)--(A1)--(-2.9,0);\node at (-2.45,0) {$\cdots$};
\draw (-2.02,0)--(u)--(v)--(-.35,0);\node at (.02,0) {$\cdots$};\draw (.25,0)--(E)--(w);
\draw[blue!65!black,thick] (w) to[out=50,in=130,looseness=1.25] (z);
\node at (2.3,.48) {$\cdots$};
\draw[orange!85!black,thick] (z) to[bend left=23] (A);\node[orange!85!black] at (1.15,-1.03) {$q$};
\node[above] at (A) {$x+j+1$};\node[below] at (E) {$x+j+q-1$};
\node at (1.57,.87) {$x+j+q$};\node[right] at (z) {$x+j+q+1$};
\node[above] at (u) {$u$};\node[above] at (v) {$v$};
\draw[dashed,blue!70!black] (u)--(-2.25,-.95) node[below] {arm};
\draw[dashed,blue!70!black] (v)--(-.35,-.95) node[below] {arm};
\end{tikzpicture}
\caption[Shifted adjacent pair inside a consecutive prefix]{The prefix contains the two adjacent roots. Opening the special Hamiltonian cycle of $K$ gives a path between its first two labels; the closing orange edge has prime-power difference $q$, while the other join is consecutive. The construction in Lemma~\ref{lem:adjacent-small-shifts} selects the prefix arithmetically.}
\label{fig:adjacent-prefix-shift}
\end{figure}

\begin{theorem}[Adjacent roots and the prime factors of $m+1$]\label{thm:adjacent-plus-two-primes}
For every even $m\ge4$ and every $r,s\ge1$, the graph $A_{m,1;r,s}$ is uniformly prime if either $m+1$ has at most two distinct prime factors or $\min(r,s)=1$.
\end{theorem}
\begin{proof}
For $m\le12$ use Theorem~\ref{thm:parity-terminal}. A bad middle block is covered by Lemma~\ref{lem:adjacent-bad-middle}; a good middle block with any of the three coprime tests in Theorem~\ref{thm:adjacent-two-primes} gives the labeling immediately. Otherwise the hypothesis of Lemma~\ref{lem:adjacent-small-shifts} holds in both signed orientations. A one-edge arm can be shifted in its entirety, proving the second assertion.

Suppose both arms have length at least two. Write $n=m+1$, odd. The shifts by one work if either $x+1$ or $x-1$ is coprime to $n$. If neither is, their odd prime factors shared with $n$ are distinct. This is impossible for a prime power $n$. If $n$ has exactly two prime factors, these two primes must obstruct the two different offsets. When $3\nmid n$, neither $x+2$ nor $x-2$ is divisible by either prime: the only nonzero differences from $x\pm1$ to $x\pm2$ are of magnitude one or three. Also $3\nmid x$ or $3\nmid y$ since $y-x=n$ is not divisible by three. The corresponding two-label shift therefore succeeds.

When $3\mid n$, the other prime is at least five, and $x\equiv1$ or $2\pmod3$. If $x\equiv1$, three obstructs $x-1$ and the other prime obstructs $x+1$. Then $x-2$ is coprime to both, and $3\nmid y$, so the left two-label shift succeeds. If $x\equiv2$, the symmetric argument uses $x+2$ and the right shift. The jump test is unnecessary if the shifted arm has length two, but is satisfied in any case. This completes the proof.
\end{proof}

\subsection{Boundary edges in odd intervals and parity-sensitive overlaps}\label{subsec:adjacent-odd-overlap}
\begin{lemma}[Prescribed odd--odd boundary edge]\label{lem:odd-special-boundary}
Let $[A,C]$ be an odd-start interval of odd order $h\ge3$. It has a coprime Hamiltonian cycle containing both boundary edges, as in Lemma~\ref{lem:odd-special-cycle}. For $h\ge5$, if $[A+1,C]$ is Hamiltonian then such a cycle can be chosen to contain the odd--odd edge $\{A,A+2\}$; if $[A,C-1]$ is Hamiltonian it can be chosen to contain $\{C-2,C\}$.
\end{lemma}
\begin{proof}
The order-three case is the natural triangle. Let $[A,C]$ have odd endpoints and odd order $h\ge5$. At least one of the even blocks $[A+1,C]$, $[A,C-1]$ is Hamiltonian. For $h=5$, their two bad-start conditions are respectively $3\mid A+1$ and $3\mid A$, so they cannot both occur. For $h\ge7$, their four endpoints are distinct and $Q_{h-1}>h-1$; hence at most one of the four endpoints is a multiple of $Q_{h-1}$. If the first block is Hamiltonian, insert $A$ into the lower boundary edge $\{A+1,A+2\}$ of its special Hamiltonian cycle. Both new edges are coprime, with differences one and two and with the two difference-two endpoints odd. This retains the upper boundary edge and creates the lower one. If the second block is Hamiltonian, insert $C$ into its upper boundary edge in the same manner.
\end{proof}

\subsection{A two-sided shift for all even cycles with adjacent roots}
An odd-order path block starting at an even label has more even than odd labels, so it has no coprime Hamiltonian cycle. This prevents a direct use of the overlapping-edge layout in that orientation. Instead we shift the middle cycle block. We choose the direction of the shift before choosing its size, keeping both ends of the shorter auxiliary block away from exceptional labels.

\begin{theorem}[Adjacent roots on every even cycle]\label{thm:adjacent-even-complete}
For every even $m\ge4$ and all positive integers $r,s$, the graph $A_{m,1;r,s}$ is uniformly prime.
\end{theorem}
\begin{proof}
By Theorems~\ref{thm:adjacent-two-primes} and~\ref{thm:adjacent-plus-two-primes} we may assume $r,s\ge2$ and that each of $m-1,m+1$ has at least three distinct prime factors. One of these odd numbers is prime to three, so $m+1\ge5\cdot7\cdot11$ and $m\ge384$.

In the full interval $[a,C]$ put $x=a+r-1$ and $y=x+m+1$, so the middle block is $[x+1,y-1]$. Lemma~\ref{lem:adjacent-bad-middle} handles a non-Hamiltonian middle block. Otherwise the three boundary tests in the proof of Theorem~\ref{thm:adjacent-two-primes} allow us to assume
\[
 \gcd(x+i,m-1)>1\qquad(i=0,1,2).
\]
These conditions persist under signed reflection, which replaces $(x,y)$ by $(-y,-x)$ and interchanges the arms. Indeed $-y+i\equiv-(x+2-i)\pmod{m-1}$.

\emph{Shift parameters.}
Write $w=\omega_{\rm p}(m+1)$. We use a length $J$ such that every $J$ consecutive integers include one coprime to $m+1$. Take
\[
\begin{array}{c|rrrrr|c}
 w&3&4&5&6&7&w\ge8\\\hline
 J&5&9&18&32&128&w2^{w-1}.
\end{array}
\]
For the first five cases summing $\lceil J/p\rceil$ over the first $w$ odd primes gives respectively $4,8,17,31,125$, all less than $J$. For $w\ge8$ inclusion-exclusion gives a count at least
\[
 J\prod_{p\mid m+1}(1-1/p)-(2^w-1).
\]
The reciprocal of the product is at most $\prod_{i=1}^w(2i+1)/(2i)\le w/2$. The latter inequality holds at eight by multiplication and follows by induction since the next factor is less than $(w+1)/w$. This proves the required interval property.

Use the even integer
\[
 k=\begin{cases}
 14 & m<1154,\\
 20 & 1154\le m<4\cdot10^6,\\
 \max\{32,2\lceil(2m)^{1/5}/2\rceil\}&m\ge4\cdot10^6 .
 \end{cases}
\]
We record the bounds $k<m/2$, $J<m/4$, $Q_k>m+1+2J$, and the following size estimate. If $2\le j\le J$, $p\le j$ is an odd prime, $P$ is its least power exceeding $j$, and $q$ is the least positive power of any given odd prime below $k$ satisfying $q\ge P-j+2$, then
\begin{equation}\label{eq:adjacent-shift-size}
 j+q<m/2.
\end{equation}
Here $P\le j^2$ and $q<kJ^2$. For clarity we verify the margins. The least products of $4,5,6,7,8$ distinct odd primes are
\[
 1155,\quad15015,\quad255255,\quad4849845,\quad111546435.
\]
Below $4\cdot10^6$ use $Q_{14}=15015$ and $Q_{20}=4849845$. For $w=3$ and $m<1154$, $P\le25$ and the least powers reaching $25$ for bases $3,5,7,11,13$ are $27,25,49,121,169$. Thus $j+q\le174$. For $1154\le m<4\cdot10^6$ and $w\le4$, $P\le49$, and the largest least power reaching $49$ among odd prime bases below $20$ is $361$. For $w=5,6$ in this range use $J+20J^2<m/2$ by the displayed products.

For $m\ge4\cdot10^6$ we have $Q_k>k^5\ge2m$ by Corollary~\ref{cor:arc-elementary-cutoff}. Here $(k+1)J^2<m/2$. Indeed, for $w\le7$ use $J\le128$ and $k+1\le33+(2m)^{1/5}$, checking at $m=4\cdot10^6$ and then by monotonicity of the ratio to $m$. For $w\ge8$ use $k+1\le(2m)^{1/5}+3$. At $w=8$ and $m=111546434$ the latter bound is below $50$ and $50\cdot1024^2<m/2$. At successive minimum values of $m$ the ratio $((2m)^{1/5}+3)/m$ decreases by a factor at least $29^{4/5}$, while $J^2$ grows by a factor at most $(9/4)^2$. This proves all the bounds.

\emph{Choosing the direction.}
Within $[x-J,y+J]$ at most one integer is divisible by $Q_k$. The following two sets of possible auxiliary endpoints are disjoint:
\[
\begin{aligned}
 S_+&=[x+1,x+m/2-1]\ \cup\ [y+1,y+J-1],\\
 S_-&=[y-m/2+1,y-1]\ \cup\ [x-J+1,x-1].
\end{aligned}
\]
They are interchanged by signed reflection in the sense that the new $S_+$ is the negative of the old $S_-$. Thus we may orient the interval so that no member of $S_+$ is divisible by $Q_k$. The auxiliary range may extend beyond the full interval, which does not affect this argument.

Choose $1\le j\le\min(s,J)$ such that $j=s$ or $\gcd(x+j,m+1)=1$. This is possible by taking $j=s$ if $s\le J$ and using the interval property otherwise. For $j=1$ apply Lemma~\ref{lem:adjacent-small-shifts}. Suppose $j\ge2$. Use the shifted cycle block
\[
 [x+j+1,y+j-1].
\]
The left arm runs from $x$ down to $a$. The right arm runs from $x+1$ up to $x+j$, followed when $j<s$ by $y+j,\ldots,C$. Its only possible jump has difference $m+1$ and is coprime by construction.

\emph{Placing and retaining the root edge.}
Take a prime $p\mid\gcd(x+2,m-1)$. It divides neither $x$ nor $x+1$. The three gcds above have pairwise disjoint prime divisors, so $p\le(m-1)/15$. Let $P$ be the least power of $p$ exceeding $j$. Use adjacent roots $x+P,x+P+1$, attached respectively to $x,x+1$ by coprime edges of difference $P$.

We need an odd $q$ with $q\ge P-j+2$, $j+q<m/2$ and $\gcd(x+j+1,q)=1$. If $p>j$, take $q=P=p$. Indeed $x+j+1\equiv j-1\not\equiv0\pmod p$, and $j+p<2p<m/2$. Otherwise $x+j+1\in S_+$, so some odd prime below $k$ does not divide it. Take the least power of that prime reaching $P-j+2$ and use~\eqref{eq:adjacent-shift-size}.

The first $q-1$ labels of the shifted block form a consecutive path containing the required root edge, since $j+1\le P$ and $P+1\le j+q-1$. The remaining block
\[
 K=[x+j+q,y+j-1]
\]
has even order $m-q+1>m/2$ and both endpoints lie in $S_+$. Since $Q_k\mid Q_{|K|}$, Theorem~\ref{thm:special-even-cycle} supplies a Hamiltonian cycle containing its lower boundary edge. Open it at that edge. Join the last prefix label consecutively to the first label of $K$, and the second label of $K$ back to $x+j+1$ by the coprime jump of difference $q$. This closes the cycle without removing the root edge. The arms and cycle now use the full interval exactly once, and reflection back preserves coprimality.
\end{proof}

\subsection{Odd-cycle adjacent roots}\label{subsec:adjacent-odd-cycles}
\begin{lemma}[Odd middle blocks with adjacent roots]\label{lem:adjacent-odd-middle}
Let $m\ge7$ be odd. If the middle cycle interval $[b,c]$, $c=b+m-1$, starts odd and either $m-1$ is a power of two or $m-2$ is a power of an odd prime other than three, the full interval admits a coprime labeling of $A_{m,1;r,s}$.
\end{lemma}
\begin{proof}
When $m-1$ is a power of two, the natural cyclic order has closing edge $\{b,c\}$, both endpoints odd, and both arms join consecutively. Otherwise let $m-2=p^h$ with $p\ne3$ odd. The two even blocks $[b+1,c]$ and $[b,c-1]$ cannot both fail the Hamiltonicity criterion, since $Q_{m-1}>m-1$. The odd-cycle insertions in Lemma~\ref{lem:odd-special-boundary} give the odd--odd root edge $\{b,b+2\}$ in the first case and $\{c-2,c\}$ in the second. The respective nontrivial arm tests are $\gcd(b+2,m-2)=1$ and $\gcd(c-2,m-2)=1$, with $c-2\equiv b-1\pmod{m-2}$. If both blocks are Hamiltonian, the two residues differ by three and cannot both be divisible by $p$. If one even block is bad, then $p$ divides one of its endpoints because $p<m-1$. Failure of the first block forces $b\equiv-1\pmod p$ ($c\equiv b+1$); failure of the second forces $b\equiv0\pmod p$ ($c-1\equiv b$). In either case both arm tests are coprime, so use the other block.
\end{proof}

\begin{theorem}[Large odd cycles and two odd arms, odd starts]\label{thm:adjacent-odd-oddstart}
For every odd $m\ge25203$ and every positive odd $r,s$, the graph $A_{m,1;r,s}$ admits a coprime labeling on every odd-start interval of its order.
\end{theorem}
\begin{proof}
Write $M=r+s+2$, even, and $N=m+M-2$. If $M\le18$, the elementary insertion bound $m-2\ge420(M+42)$ applies to Theorem~\ref{thm:long-cycle-arc} with $d=1$. For even $20\le M\le300$, $Q_M-M+1\ge420(M+42)$: use $Q_{20}=4849845$ for $20\le M\le30$ and $Q_M>M^5$ for $M\ge32$. If $Q_M\le N-1$, then $m-2\ge Q_M-M+1$, so again use the elementary insertion bound. For even $M\ge302$, the condition $Q_M\le N-1$ implies $m-2\ge3\cdot10^5M(\log(2M))^2$ by the estimates in Theorem~\ref{thm:adjacent-large-sameparity}. Thus assume $Q_M>N-1$.

Both possible end cycle blocks start odd since the full interval starts odd and $M-2$ is even. They have special Hamiltonian cycles by Lemma~\ref{lem:odd-special-boundary}. The even path blocks have endpoint sets $\{a,B\}$ and $\{C_0-1,C\}$ where $B=a+M-1$, $C_0=a+m-1$. If both fail, uniqueness of a $Q_M$-multiple in the interval forces $B=C_0-1$, so $M=m-1$ and $b=B=a+m-2$ is an even multiple of $Q_M=Q_m$. Otherwise an overlapping-edge layout succeeds.

In the exceptional case put $r\le s$, so $r+s=m-3$, $s\ge(m-3)/2$, $r\le(m-3)/2$. Place the longer arm on the left of the prospective middle block, with $x=a+s-1=b-r-2$ and $y=x+m+1=b+m-r-1$, both odd. Shift the cycle one label left to $J=[x,y-2]$; the moved label $y-1$ starts the longer arm, the right arm starts at $y$. The shorter-arm attachment root is $b+2$, the longer-arm root is $b+1$; their distances to $y,y-1$ are both $m-r-3$, positive odd numbers below $m$, and the offsets from $b$ imply coprimality.

To construct the odd cycle retaining their edge, reserve $b,b+1$ and use $[x,b-1]$ (odd-start odd order $r+2\ge3$) and $[b+2,y-2]$ (even order $m-r-4>m/3$). The first has a special odd Hamiltonian cycle. The second has nonzero endpoint offsets of magnitude less than $m$ from $b$ and prime product exceeding $m$; it has a special even cycle. Open each along its boundary edge facing the reserve. Connect $b-1$ to $b+2$ through $b,b+1$ and join $b-2$ to $b+3$ by a coprime five-jump. This forms the odd Hamiltonian cycle with the required root edge.

The remaining left arm block $[a,x-1]$ has even order $s-1>m/3$ and both endpoints differ from $b$ by nonzero offsets below $m$. Its prime product exceeds $m$, so it is Hamiltonian. We need a coprime odd jump $d_0$ from $y-1$ into this block, with
\[
                       m+1\le d_0\le m+s-1.
\]
Write $w=y-1-b=m-r-2$, with $0<w<m$. Take even $k=2\lfloor\sqrt m/2\rfloor$; $Q_k>k^5>m$, so some odd prime $p<k\le\sqrt m$ does not divide $w$. With $X=(m+1)/p>\sqrt m>25$, two successive applications of Nagura's prime interval theorem supply distinct odd primes in $(X,36X/25]$. Since $s\ge(m-3)/2$ and $m\ge25203$, $36(m+1)/25<m+s-1$, so both primes are less than $m$ and yield jumps in the required window when multiplied by $p$. At most one of them divides $w$, as both exceed $\sqrt m$. Choose the other, $q$, and use $d_0=pq$. Both prime factors are below $m$ and divide $b$ but neither divides $w$, so $\gcd(y-1,d_0)=1$. Its landing label belongs to the remaining even block; open a Hamiltonian cycle there and traverse it after the moved label. The other arm is consecutive. All labels are used exactly once, proving the assertion.
\end{proof}

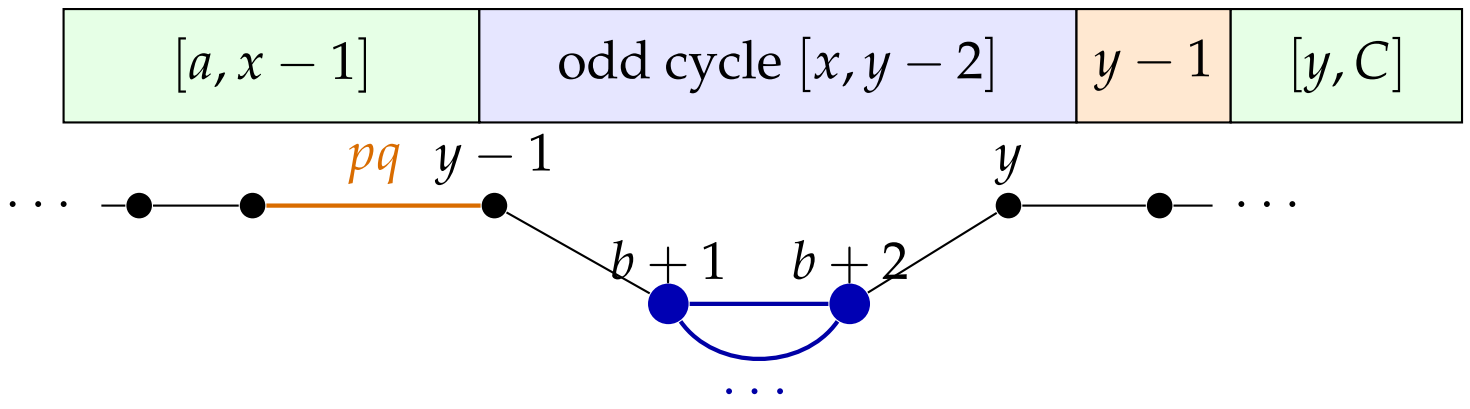
\begin{figure}[!htbp]
\centering
\begin{tikzpicture}[font=\small,v/.style={circle,fill=black,inner sep=1.7pt},rt/.style={circle,fill=blue!70!black,inner sep=2.7pt}]
\draw[fill=green!10] (-4.6,1.2) rectangle (-1.85,1.95);
\draw[fill=blue!10] (-1.85,1.2) rectangle (2.1,1.95);
\draw[fill=orange!18] (2.1,1.2) rectangle (3.12,1.95);
\draw[fill=green!10] (3.12,1.2) rectangle (4.65,1.95);
\node at (-3.22,1.58) {$[a,x-1]$};
\node at (.13,1.58) {odd cycle $[x,y-2]$};
\node at (2.61,1.58) {$y-1$};\node at (3.89,1.58) {$[y,C]$};
\node[rt] (u) at (-.6,0) {};\node[rt] (v) at (.6,0) {};
\draw[blue!65!black,thick] (u)--(v);
\draw[blue!65!black,thick] (u) to[bend right=55] node[below] {$\cdots$} (v);
\node[above] at (u) {$b+1$};\node[above] at (v) {$b+2$};
\node[v] (w) at (-1.75,.65) {};\node[above] at (w) {$y-1$};
\node[v] (l) at (-3.35,.65) {};\node[v] (ll) at (-4.1,.65) {};
\draw (u)--(w);\draw[orange!85!black,thick] (w)--node[above] {$pq$} (l);
\draw (l)--(ll)--(-4.35,.65);\node[left] at (-4.35,.65) {$\cdots$};
\node[v] (y) at (1.65,.65) {};\node[above] at (y) {$y$};
\node[v] (yy) at (2.65,.65) {};\draw (v)--(y)--(yy)--(3,.65);\node[right] at (3,.65) {$\cdots$};
\end{tikzpicture}
\caption[Odd-cycle repair with a composite arm jump]{In the exceptional overlapping-edge layout of Theorem~\ref{thm:adjacent-odd-oddstart}, perform a one-label left shift of the cycle. The moved label $y-1$ begins the longer arm and a composite jump $pq$ lands in the remaining even arm block. The adjacent roots near the primorial reference are $b+1,b+2$.}
\label{fig:adjacent-odd-composite}
\end{figure}

\begin{corollary}[New odd-cycle adjacent-root families]\label{cor:adjacent-odd-prime-families}
Let $m\ge7$ be odd. If $m-1$ is a power of two or $m-2$ is a power of an odd prime other than three, then $A_{m,1;r,s}$ is uniformly prime for arbitrary arms of opposite parity. If moreover $m\ge25203$, it is uniformly prime for every admissible pair of arms, that is, whenever at least one arm is odd.
\end{corollary}
\begin{proof}
For opposite arm parities, the middle cycle block can start odd by interchanging the two arms; Lemma~\ref{lem:adjacent-odd-middle} applies. If both arms are odd, an even-start full interval has an odd-start middle cycle block and the same lemma applies. An odd-start full interval is settled by Theorem~\ref{thm:adjacent-odd-oddstart} in the asserted range. The remaining both-even arm case violates the independence condition.
\end{proof}

\subsection{Prime-power boundary scaffolds for distinct roots}
The middle-block and crossed-arc constructions can be replaced by a
bounded two-ended scaffold when a nearby odd integer is a prime power.
Unlike the common-root scaffolds of Lemma~\ref{lem:boundary-scaffold},
the scaffold must retain an entire arc of prescribed length between
the two distinct roots. It is sometimes essential to leave an
\emph{even} middle interval: for two odd arms on an even-start
interval with adjacent roots, the unique odd--odd edge of the
cycle must lie between those roots.

\begin{theorem}[Odd cycles with short attachment distance and prime-power offsets]\label{thm:distinct-root-scaffolds}
Let $m\ge19$ be odd, $1\le d\le4$, and suppose that for some
$h\in\{1,2,3,4\}$,
\[
                   m-2h=p^e,\qquad p>2h+5,
                   \quad p\text{ prime},\quad e\ge1.
\]
Then the following statements hold for $A_{m,d;r,s}$, with positive arm lengths.
\begin{enumerate}
\item If the arms have opposite parity, the graph is uniformly prime,
      without upper bounds on either arm.
\item If both arms are odd, every even-start interval admits a coprime
      labeling. If additionally $\min(r,s)=1$, the graph is uniformly prime.
\item If $d=1$ and $m\ge25203$, uniform primality holds precisely when
      at least one arm length is odd.
\end{enumerate}
Two even arms never give a uniformly prime graph in this range.
\end{theorem}

\begin{proof}
Write $q=p^e=m-2h$. We first consider a core with arm lengths $u,v$,
whose order is $N=m+u+v$. On an interval $[a,C]$, put
\[
 c=u+v+2h-1,\qquad C=a+q+c.
\]
The core labeling will use $w$ cycle vertices outside a middle
interval, with $d+1\le w\le9$. Set $L+R=w+u+v$, with $L,R\ge0$.
The two boundary blocks contain the labels
\[
 a+i\ (0\le i<L),\qquad a+q+i\ (c-R+1\le i\le c).
\]
Their complement $J=[a+L,a+q+c-R]$ has order $m-w$. Choose a pair
of consecutive ports at either boundary of $J$ (its first two
labels or its last two labels). Encode all these labels by pairs
$(\sigma,i)$, representing $a+\sigma q+i$, $\sigma\in\{0,1\}$.
A same-row edge is permitted if its positive difference has prime
support contained in $\{2,3,5\}$ and the gcd test holds modulo $30$.
An opposite-row edge is permitted only between equal offsets $i$,
and only if $p\nmid a+i$. Any such edge between the boundary labels
or ports has $0\le i\le c$, since the lower row has nonnegative
offsets and the upper row has offsets at most $c$.

In the profiles below, $u+v\le6$, so $c\le2h+5<p$.
Thus there is at most one forbidden index $i_*$ in $[0,c]$.
The value $i_*=-1$ denotes absence of a forbidden index.
All edge tests are determined by the finite key
\[
       (d,h,\text{profile},q\bmod30,a\bmod30,i_*).
\]
In particular $q$ is a unit modulo $30$.

The boundary certificate consists of two ordered paths. The first,
$P$, goes from one leaf to the other, with roots at positions $u$
and $u+d$ (numbering from zero); the middle $d$ edges are the
short cycle arc. The second, $B$, goes between these two roots and
uses the pair of ports as successive internal vertices. It is
otherwise disjoint from $P$, and the union of the paths consists
of all $L+R$ boundary labels and both ports, each label occurring
only once except for the shared roots. All edges except the
virtual edge between the ports pass the edge tests. If $w$ is
even, the certificate requires $a+L$ odd. Then $J$ has odd order
and admits a special odd cycle by Lemma~\ref{lem:odd-special-boundary}.
If $w$ is odd, it requires
\[
          a+L\not\equiv0\pmod{15},\qquad
          a+q+c-R\not\equiv0\pmod{15}.
\]
Now $J$ has even order at least $10$, so its two endpoints are
not multiples of $Q_{m-w}$ and Theorem~\ref{thm:special-even-cycle}
gives a special Hamiltonian cycle. In either case the special
cycle contains the selected boundary edge. Open it at that edge
and replace the virtual port edge in $B$ by the resulting
Hamiltonian path through $J$. The short arc has length $d$; the
other arc originally has $w-d+2$ edges and now has
$w-d+2+(m-w)-2=m-d$ edges. The two arm lengths are unchanged.
The construction is bijective, uses every label in $[a,C]$, and
has all edges coprime.

The eight profiles used are as follows. The optional requirements
on $P$ refer to the first leaf carrying $a$ and the last leaf
carrying $C$.
\begin{center}\small
\begin{tabular}{ccl}
\toprule
$(u,v)$ & Start parity & Required terminals\\
\midrule
$(1,1)$ & even & none\\
$(1,3)$ & even & upper\\
$(3,3)$ & even & both\\
$(1,2)$ & even & none\\
$(1,4)$ & even & upper\\
$(3,2)$ & even & both\\
$(1,1)$ & odd  & none\\
$(1,3)$ & odd  & upper\\
\bottomrule
\end{tabular}
\end{center}
For each of the sixteen pairs $(d,h)\in\{1,2,3,4\}^2$,
all eight profiles have a boundary certificate for every
admissible key, in fact for every one of the eight unit residues
of $q$, all fifteen residues of the specified start parity and
all $c+2$ values of $i_*$. This is a finite certificate of
$151\,680$ cases. The supplementary data
\texttt{distinct\_root\_scaffolds.csv.gz} and the independent
verifier \texttt{verify\_distinct\_root\_scaffolds.py} check exact
key coverage, the two paths, their intersections and endpoints,
the ports, parity, both possible middle-block conditions and all
edge tests by integer arithmetic. The largest number of boundary
vertices is fifteen. Thus this verification does not enumerate
graph orders or test a finite set of interval starts in lieu of
the universal assertion.

For opposite arm parities take $r$ odd and $s$ even. The full
order is even, so signed reflection permits an even start.
Use core $(1,2)$ directly; when $r=1,s\ge4$ use $(1,4)$
and restore the $s-4$ upper labels consecutively; when
$r\ge3,s\ge2$ use $(3,2)$ and restore the $r-3$ lower and
$s-2$ upper labels. The deletions are even and the required
terminals are specified in the profiles, so
Lemma~\ref{lem:two-leaf-terminal} applies. Signed reflection,
if used, is undone after the labeling. For two odd arms and
even starts, order $r\le s$ and use $(1,1)$, $(1,3)$ or $(3,3)$
in exactly the same way. For odd starts with $r=1$, use
the last two profiles, extending the longer arm by an even
number of consecutive upper labels when necessary.
These arguments prove the first two assertions for all lengths.
When $d=1$ and $m\ge25203$, Theorem~\ref{thm:adjacent-odd-oddstart}
also covers odd starts for two arbitrary odd arms. The
independence obstruction in Proposition~\ref{prop:two-leaf-alpha}
excludes two even arms and completes the third assertion.
\end{proof}

In particular each offset $2h$ in the theorem gives infinitely
many cycle lengths, by taking $e=1$ and arbitrarily large primes.
The offsets $4,6,8$ are not restricted to the earlier
$m-2$ prime-power family. For $d=2,3,4$ and two odd arms longer
than one, odd starts are not settled by this certificate.

\subsection{A linear sufficient bound for two-ended insertions}

The logarithmic loss in the general two-ended insertion theorem can be removed asymptotically. Instead of fixing the two block sizes before making the root jumps, we choose the jumps first and place the common boundary between their landing labels.

\begin{theorem}[Linear two-ended path insertion]\label{thm:linear-two-ended-insertion}
Fix $\varepsilon>0$. There is a $t_0(\varepsilon)$ such that the following holds. Let $H$ have order $M\ge3$, with specified roots $u,v$, possibly coincident, and let $N=M+t$, where
\[
 t\ge \max\{t_0(\varepsilon),(7+\varepsilon)M\}.
\]
Put $k=2\lceil3\sqrt N\rceil$. Suppose that the two labeling conditions of Theorem~\ref{thm:two-ended-path-insertion} hold for this $k$ (with no requirement that~\eqref{eq:arc-jump-condition} hold). Then the graph obtained by adjoining a path with $t$ internal vertices between the roots, or a cycle with $t+1$ edges at their common root, is uniformly prime.
\end{theorem}

\begin{proof}
Take $t_0(\varepsilon)$ sufficiently large that $k\ge12$, $Q_k>N-1$ by Lemma~\ref{lem:two-factor-jump}, using $k=O(\sqrt{t})$ uniformly in $M\le t/(7+\varepsilon)$. Start with a positive label interval $[a_0,C_0]$ of order $N$. Its two possible extreme core blocks have length $M$. Each may be regarded as the first $M$ labels of a signed interval, negating all labels in the right-end placement. In the selected orientation denote the full interval by $[a,C]$, and put $b=a+M$. The parity and first-label avoidance assumptions apply to both such orientations.

We will choose a core labeling with nonexceptional roots and with $Q_k\nmid b,C$, and assign the two root labels $x,w$ so that $x$ is odd if $b$ is even and $w$ is odd if $C$ is even. The first labeling condition permits this assignment, also when the roots coincide. We seek odd coprime jump sizes $J,J'$ for these respective roots with landing labels $y=x+J$, $y'=w+J'$ satisfying
\begin{equation}\label{eq:linear-insertion-landings}
 y-b\ge2k,\quad C-y'\ge2k,\quad
 y'-y\ge4k+2,\qquad Q_k\nmid y+1,\ y'-1.
\end{equation}
For such landings, let $h=\lfloor(y+y')/2\rfloor$ and split the unused labels into $[b,h]$ and $[h+1,C]$. The first landing is central in the first block and the second is central in the second block, with both margins at least $2k$. Apply the reflected form of Lemma~\ref{lem:directed-central-path} to join $y$ to $h$ and its ordinary form to join $y'$ to $h+1$. Their parity hypotheses follow from the odd jumps and the assignment of the roots; the endpoints $b,C$ and the two indicated neighboring labels are nonexceptional. The two Hamiltonian paths, their consecutive joining edge, and the two root jumps give the required insertion.

\emph{No multiple of $Q_k$ in the interval.}
Choose $\eta=(1-7/(7+\varepsilon))/16>0$. For $i=0,1,2$, choose distinct odd primes $p_{i+1}$ in the windows
\[
 \left[\frac N2+\eta t+i(M+2\eta t),\ 
       \frac N2+2\eta t+i(M+2\eta t)\right].
\]
The prime number theorem supplies them for all sufficiently large $t$, uniformly in $M$, as the windows have length $\eta t$ and endpoints of order $t$. They satisfy
\[
 N/2<p_1<p_2<p_3\le t-M-2\eta t,
 \qquad p_{i+1}-p_i\ge M+\eta t\quad(i=1,2).
\]
For the upper bound use $t/2-7M/2\ge8\eta t$; the last window ends at $N/2+2M+6\eta t\le t-M-2\eta t$.

A prime in this pool cannot divide labels in both possible extreme core blocks. Indeed, the absolute difference of any such pair of labels is between $N-2M+1=t-M+1$ and $N-1$. This difference is strictly between $p_i$ and $2p_i$. Thus the subsets of the three primes dividing any of the labels in the respective core blocks are disjoint. At least one of these subsets has size at most one. In that orientation two pool primes are coprime to \emph{every} core label, independently of which admissible core labeling is used. Assign the roots according to parity as above and use the smaller of the two primes for $x$ and the larger for $w$. Since a jump $p$ from a core label $\xi$ has landing offset
\[
 p-M\le\xi+p-b\le p-1,
\]
the landing margins are $\gg_\varepsilon t$ and the separation is at least $\eta t+1$. For large $t$ these give~\eqref{eq:linear-insertion-landings}; the exceptional-label restrictions are vacuous.

\emph{A multiple $z$ of $Q_k$ in the interval.}
There is at most one such label. Orient the core exactly as in the proof of Theorem~\ref{thm:two-ended-path-insertion}: if $z$ is an extreme label, put the core there and use first-label avoidance; if it is interior, choose an extreme core whose enlarged block (including its adjacent label) avoids it. The enlarged blocks are disjoint, since $t>M+1$. This makes both roots, $b$, and $C$ nonexceptional in signed coordinates. With the same root assignment as above, apply Lemma~\ref{lem:two-factor-jump} to each root, using the respective jump windows
\[
 [t/3,3t/8],\qquad [3t/4,7t/8].
\]
Take integer endpoints by rounding inward. Their widths are positive constant multiples of $t\asymp N$ and each is contained in $[1,N-1]$ for large $t$. The lemma supplies at least two distinct odd coprime jumps in each window; at most one jump for the first root has $y+1=z$, and at most one for the second root has $y'-1=z$. Avoid them. Since $M\le t/(7+\varepsilon)$, both outer landing margins and their separation are bounded below by a positive absolute multiple of $t$, uniformly in the previous choices. In particular the first margin is at least $t/3-M$, the second at least $t/8$, and the separation at least $3t/8-M+1$. These give~\eqref{eq:linear-insertion-landings}.

The construction in either case uses the full interval exactly once. Negation back to positive labels when necessary preserves gcds. Since the start was arbitrary, the enlarged graph is uniformly prime.
\end{proof}

\begin{corollary}[Linear long-arc and subdivision bounds]\label{cor:linear-long-arcs}
For every $\varepsilon>0$ there is a constant $t_0(\varepsilon)$ such that:
\begin{enumerate}
\item For $A_{m,d;r,s}$ with $1\le d\le m/2$, $r,s\ge1$, if
\[
 m-d-1\ge \max\{t_0(\varepsilon),(7+\varepsilon)(d+r+s+1)\},
\]
then the graph is uniformly prime if and only if $m$ is even or at least one of $r,s$ is odd.
\item Every graph $H$ satisfying the flexible-endpoint hypothesis of Corollary~\ref{cor:long-edge-subdivision} admits a uniformly prime subdivision of the specified edge with any even number $t\ge\max\{t_0(\varepsilon),(7+\varepsilon)|V(H)|\}$ of new vertices.
\end{enumerate}
\end{corollary}
\begin{proof}
The parity and avoidance arguments in the proof of Theorem~\ref{thm:long-cycle-arc} verify exactly the two labeling conditions, independently of the numerical size condition on $t$ used there. Thus Theorem~\ref{thm:linear-two-ended-insertion} applies, and the independence obstruction proves necessity. For the second assertion, the edge endpoints always include an odd label, since the original edge is coprime; an even $t$ requires one odd root. The assumed avoidance condition supplies the second labeling hypothesis. Insert the path and remove the original edge.
\end{proof}

In particular the sufficient long-arc size is now $O(d+r+s+1)$ uniformly in all three core parameters, compared with the earlier $O(M(\log(2M))^2)$ cutoff. This is independent of the arithmetic form of the cycle length. The constant $7$ here is a sufficient asymptotic ratio, not a claimed optimum. The earlier explicit cutoff and boundary scaffold theorems remain useful outside this asymptotic statement.

\subsection{Reduction to the remaining two-leaf forms}
Corollary~\ref{cor:all-common-and-stem} completely resolves every fork and common-root form $F_{m,\ell;r,s}$, including every cycle length, stem length and pair of positive arm lengths. By the structural classification, the full two-leaf independence criterion is now equivalent to its restriction to admissible distinct-root graphs $A_{m,d;r,s}$. Theorem~\ref{thm:adjacent-even-complete} settles all adjacent roots on even cycles. Thus any remaining counterexample has either $d\ge2$ or $d=1$ and $m$ odd, with at least one odd arm in the latter case. Theorem~\ref{thm:crossed-arc-families} and Corollary~\ref{cor:adjacent-odd-prime-families} exclude further families. The prime-power boundary scaffolds of Theorem~\ref{thm:distinct-root-scaffolds} also exclude mixed-parity arms at distances one through four for the four indicated arithmetic offsets, and all admissible arms at distance one for sufficiently large cycle length in those families. Corollary~\ref{cor:linear-long-arcs} also excludes every admissible distinct-root graph whose longer arc satisfies its linear dominance bound. The absolute order bound in Theorem~\ref{thm:explicit-global-two-leaf} still applies to that remaining form.

\subsection{A tree consequence of the common-root shift construction}
The one- and two-label shifts above preserve two extreme pendant leaves when the pendant lengths exceed the shift. Deleting one edge of the cycle incident to its common root therefore transfers these constructions to a rooted tree problem.

\begin{corollary}[Five-leaf trees from odd middle-leg shifts]\label{cor:five-leaf-arithmetic-shifts}
Suppose $\ell$ is odd, $\omega_{\rm p}(\ell+2)\le3$ and $d,e\ge4$. Then the tree $T(d,e;r,s,u,v;\ell)$ is uniformly prime for arbitrary positive exterior lengths $r,s,u,v$.
\end{corollary}
\begin{proof}
The cases $\ell=1,3$ follow from Theorem~\ref{thm:five-leaf-prime-power}. Put $m=\ell+1\ge6$, $n=m+1$, and $p=d-1\ge3$, $q=e-1\ge3$. We claim that the common-root graph $F_{m,0;p,q}$ has coprime labelings with the two pendant leaves at the numerical extremes. On any such interval use the middle-block notation of Definition~\ref{def:two-boundary-access}. If the middle block is not Hamiltonian, Lemma~\ref{lem:common-bad-middle} gives the labeling with shift $j=1$ or $2$; its moved arm is longer than $j$, so its terminal remains at its original extreme. With a Hamiltonian middle block and two-boundary access both arm labelings are consecutive and retain their terminals.

Otherwise orient with $x$ even and $y=x+n$ odd. If one of $x-2,x-1,x+1,x+2$ is coprime to $n$, the appropriate shift of Lemma~\ref{lem:common-boundary-shifts} works. Again both lengths exceed the shift, so both terminal labels are retained. If all four gcd tests fail, their prime divisors of $n$ are odd. A prime at least five covers at most one of the four offsets, and three covers at most two. Since $\omega_{\rm p}(n)\le3$, necessarily three is a divisor of $n$ and every prime divisor of $n$ is coprime to $x$ and $y$ (each must obstruct at least one of the offsets). Then $k=n/3$ is odd, $1\le k<n$, and $\gcd(x,k)=\gcd(y,n-k)=1$ because $y$ is odd. The label $x+k$ gives two-boundary access, a contradiction. Thus the two-terminal common-root assertion holds.

Delete one cycle edge incident to its root. This turns its cycle into the third pendant leg of length $m-1=\ell$, with the same two prescribed terminal leaves. On the middle interval of Lemma~\ref{lem:five-leaf-overlap}, use this two-terminal tripod and graft both exterior branches without overlap.
\end{proof}

\chapter{Three-arm cycles, triangular expansions and cactus graphs}\label{nav:chap:cactus}

The chapter has three layers. Sections~\ref{nav:sec:three-arms}--\ref{nav:sec:growing-cactus-cores} establish long-path constructions, general subdivision criteria and growing-core bounds. Sections~\ref{nav:sec:rooted-triangular-cacti}--\ref{nav:sec:decorated-spines} develop exact triangular-expansion classifications. The last two sections treat square chains and other cactus constructions.

\noindent\textbf{Guide to exact triangular-expansion results.} The structural reduction in Section~\ref{nav:sec:rooted-triangular-cacti} is followed by the arithmetic states and matching finite certificates for each base-tree topology. To locate the final result without following all intermediate length regimes, use the following references:
\begin{itemize}
\setlength{\itemsep}{1pt}
\item Paths and one branching vertex: Theorem~\ref{thm:all-triangular-chain-tail} and Theorem~\ref{thm:complete-single-branch-expansion}.
\item Four leaves: Section~\ref{nav:sec:four-leaf-triangular}, in particular Corollary~\ref{cor:triangular-cactus-four-leaf-complete}.
\item Five leaves: Sections~\ref{nav:sec:five-spider-expansions}--\ref{nav:sec:triple-exterior-roots} culminate in Theorem~\ref{thm:five-leaf-triangular-all-roots}. In the three-degree-three topology, the branch roots, connector interiors and exterior arms are treated separately.
\item Unbounded numbers of branches with bounded decorations: Section~\ref{nav:sec:decorated-spines}, culminating in Theorem~\ref{thm:spine-four-edge-all-roots}.
\end{itemize}
The finite certificate conditions remain alongside the arithmetic lemmas to which they apply; the classifications combine those lemmas over unrestricted length domains.

\section{Three-arm triangles and finite-core reductions}\label{nav:sec:three-arms}
\begin{definition}[Three-arm triangles]\label{def:three-arm-triangles}
Let $T_{r,s,t}$ be the triangle with internally disjoint paths of lengths $r,s,t$ attached at its three distinct vertices.
\end{definition}
\begin{figure}[!htbp]
\centering
\begin{tikzpicture}[x=1cm,y=1cm,font=\small,dot/.style={circle,fill=black,inner sep=2pt},core/.style={circle,fill=blue!65!black,inner sep=2.7pt},leaf/.style={circle,fill=black!65,inner sep=1.8pt},term/.style={circle,fill=teal!70!black,inner sep=2.8pt},num/.style={circle,draw,fill=white,inner sep=1.5pt,minimum size=5.5mm},numblue/.style={num,draw=blue!70!black,fill=blue!9},numred/.style={num,draw=red!65!black,fill=red!8},boxnode/.style={rectangle,rounded corners=2pt,draw,fill=white,inner sep=3pt},blue/.style={blue!65!black,semithick},light/.style={black!60},red/.style={red!65!black,semithick}]
\coordinate (v0) at (0.000,0.650);
\coordinate (v1) at (-0.563,-0.325);
\coordinate (v2) at (0.563,-0.325);
\coordinate (a0p0) at (0.000,1.300);
\coordinate (a1p0) at (-1.126,-0.650);
\coordinate (a1p1) at (-1.689,-0.975);
\coordinate (a2p0) at (1.126,-0.650);
\coordinate (a2p1) at (1.689,-0.975);
\coordinate (a2p2) at (2.252,-1.300);
\draw (v0)--(v1);
\draw (v1)--(v2);
\draw (v2)--(v0);
\draw (v0)--(a0p0);
\draw (v1)--(a1p0);
\draw (a1p0)--(a1p1);
\draw (v2)--(a2p0);
\draw (a2p0)--(a2p1);
\draw (a2p1)--(a2p2);
\node[core] at (v0) {};
\node[core] at (v1) {};
\node[core] at (v2) {};
\node[leaf] at (a0p0) {};
\node[leaf] at (a1p0) {};
\node[leaf] at (a1p1) {};
\node[leaf] at (a2p0) {};
\node[leaf] at (a2p1) {};
\node[leaf] at (a2p2) {};
\end{tikzpicture}
\caption[A triangle with three pendant paths $T_{1,2,3}$]{The graph $T_{1,2,3}$: pendant paths of lengths one, two and three meet the three distinct vertices of a triangle.}
\label{fig:triangle-three-arms}
\end{figure}
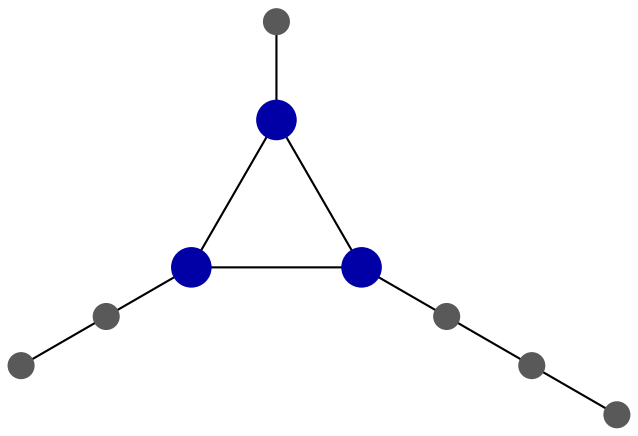

\begin{theorem}\label{uni:thm:evenarms}
If $r,s,t$ are all even positive integers, then $T_{r,s,t}$ is not uniformly prime.
\end{theorem}
\begin{proof}
Write $r=2u,s=2v,t=2w$. An independent set contains at most one triangle vertex and at most $u+v+w$ vertices outside the triangle, so $\alpha(T_{r,s,t})\le u+v+w+1$. Since the graph has $2(u+v+w)+3$ vertices, Theorem~\ref{uni:thm:alpha} applies.
\end{proof}
\begin{lemma}[Finite-template principle]\label{uni:lem:template}
Fix $s\ge1$. Suppose finitely many permutations of $0,\ldots,s+4$ are specified as label offsets for the vertices of $T_{1,s,1}$, with the vertex on the third arm assigned offset $s+4$ in every permutation. If for every residue $a$ modulo $P_{s+5}$ at least one permutation gives an $a$-prime labeling, then $T_{1,s,t}$ is uniformly prime for every $t\ge1$.
\end{lemma}
\begin{proof}
Theorem~\ref{uni:thm:period} establishes validity for all positive $a$. For $t>1$, append the labels $a+s+5,\ldots,a+s+t+3$ consecutively to the third arm, whose initial endpoint has label $a+s+4$. This preserves coprimality and uses the required label interval.
\end{proof}
\begin{theorem}\label{uni:thm:fourfamilies}
For each $s\in\{1,2,3,4\}$ and every $t\ge1$, the graph $T_{1,s,t}$ is uniformly prime.
\end{theorem}
\begin{proof}
For each $s$, use the templates in Tables~\ref{uni:tab:s12} and~\ref{uni:tab:s34}. Each tuple lists, in order, the offsets for the triangle vertices $A,B,C$, the leaf at $A$, the $s$ path vertices at $B$ (outward), and the first path vertex at $C$. All offsets are distinct and exhaust $0,\ldots,s+4$. The last offset is $s+4$. The complete-period verification described in Appendix Section~\ref{uni:app:certificate} proves that every residue class has a valid template. Lemma~\ref{uni:lem:template} completes the proof.
\end{proof}
\begin{table}[ht]\centering\small
\begin{tabular}{ccl}\toprule $s$ & row & offsets $(A,B,C;\text{leaf};\text{path at }B;\text{first at }C)$\\\midrule
1&1&$(0,2,4;1;3;5)$\\
1&2&$(1,3,2;0;4;5)$\\
1&3&$(1,3,4;0;2;5)$\\\midrule
2&1&$(0,4,5;1;2,3;6)$\\
2&2&$(2,0,1;3;4,5;6)$\\
2&3&$(1,2,5;0;3,4;6)$\\
2&4&$(1,4,5;0;3,2;6)$\\\bottomrule
\end{tabular}\caption{Templates for $s=1,2$.}\label{uni:tab:s12}\end{table}
\begin{table}[ht]\centering\small
\begin{tabular}{ccl}\toprule $s$ & row & offsets $(A,B,C;\text{leaf};\text{path at }B;\text{first at }C)$\\\midrule
3&1&$(1,2,6;0;3,4,5;7)$\\
3&2&$(1,3,2;0;4,5,6;7)$\\
3&3&$(1,5,6;0;4,3,2;7)$\\
3&4&$(2,4,6;3;5,0,1;7)$\\\midrule
4&1&$(2,0,1;3;4,5,6,7;8)$\\
4&2&$(5,0,7;6;1,2,3,4;8)$\\
4&3&$(1,2,3;0;7,6,5,4;8)$\\
4&4&$(0,2,7;1;3,4,5,6;8)$\\
4&5&$(5,6,7;0;1,2,3,4;8)$\\
4&6&$(2,4,3;1;0,5,6,7;8)$\\\bottomrule
\end{tabular}\caption{Templates for $s=3,4$.}\label{uni:tab:s34}\end{table}
\begin{remark}
The finite-template proof is exact, not statistical: $P_6=P_7=30$ and $P_8=P_9=210$, so there are respectively $30,30,210,210$ cases. Each is checked by integer gcd operations; the independently supplied certificate file records a successful template for each residue. The tables and verifier together form the finite proof certificate.
\end{remark}

\subsection{Two prescribed ends and one short arm}

\begin{theorem}[Triangles with a unit arm and two arbitrary arms]\label{thm:triangle-unit-arm}
For every $r,s\ge1$, the graph $T_{1,r,s}$ is uniformly prime. Moreover, the leaves of its arms of lengths $r$ and $s$ can receive the least and greatest labels, respectively, in every translated interval.
\end{theorem}
\begin{proof}
First consider $T_{1,1,1}$, with triangle vertices $A,B,C$ and corresponding leaves $A',B',C'$. The following templates give offsets from an arbitrary starting integer $a$. In all cases $B'$ receives offset zero and $C'$ receives offset five.
\[
\begin{array}{c|rrrrrr}
\text{Condition}&A&B&C&A'&B'&C'\\ \hline
a\text{ even},\ a\equiv1\pmod3 &1&3&4&2&0&5\\
a\text{ even},\ a\not\equiv1\pmod3 &3&1&2&4&0&5\\
a\text{ odd},\ a\not\equiv2\pmod3 &2&1&4&3&0&5\\
a\text{ odd},\ a\equiv2\pmod3 &2&3&4&1&0&5
\end{array}
\]
All nonconsecutive edges have difference two or three. For the difference-two edges both labels are odd under the indicated parity condition; for the difference-three edges neither label is zero modulo three under the indicated congruence condition. Each row is a permutation of the six offsets, so the table proves the assertion for the unit arms.

For arbitrary $r,s$, in an interval of $r+s+4$ labels beginning at $a$, place this six-vertex core on $[a+r-1,a+r+4]$. Extend the $B'$ arm by the $r-1$ preceding labels in decreasing order, and the $C'$ arm by the $s-1$ following labels in increasing order. All new edges have difference one and both final leaves are at the required extremes. The construction is valid for every positive $a$ and proves the result without an upper bound on either arm.
\end{proof}

\begin{theorem}[Two arms of length two]\label{thm:triangle-two-two}
For every $t\ge1$, the graph $T_{2,2,t}$ is uniformly prime if and only if $t$ is odd.
\end{theorem}
\begin{proof}
Necessity is Theorem~\ref{uni:thm:evenarms}. For odd $t$ the total order is even, so reflection permits assuming an odd starting label $a$. Consider $T_{1,2,2}$, with triangle vertices $A,B,C$, the leaf $A'$ at $A$, and paths $B,B_1,B_2$ and $C,C_1,C_2$. The following two templates give offsets on the first eight labels.
\[
\begin{array}{c|rrrrrrrr}
 &A&B&C&A'&B_1&B_2&C_1&C_2\\ \hline
5\nmid a&6&5&4&7&0&1&3&2\\
5\mid a&2&1&0&7&6&5&4&3
\end{array}
\]
In the first row the only nonconsecutive edges have offset pairs $(4,6)$ and $(0,5)$; these are coprime because $a$ is odd and $5\nmid a$. In the second row these pairs are $(0,2),(2,7),(1,6),(0,4)$. The dyadic differences join odd labels, while the differences five have smaller offsets one and two and are coprime since $5\mid a$. The final label of the block is always assigned to $A'$. Extend the unit arm by the remaining $t-1$ consecutive labels. This establishes the odd-start case; negation and a period translation, or reflection of the corresponding signed interval, gives the even-start case because the total order is even.
\end{proof}

\begin{theorem}[A bounded odd arm and arbitrary other lengths]\label{thm:triangle-bounded-odd-arm}
If $u\in\{1,3,5,7,9,11\}$, then $T_{u,r,s}$ is uniformly prime for all $r,s\ge1$, with the two leaves at the ends of the label interval on the arms of lengths $r,s$, respectively.
\end{theorem}
\begin{proof}
The file \texttt{triangle\_terminal\_adaptive.csv} supplies exact terminal templates for the graphs $T_{u,1,1}$ of order $u+5$. The vertex order is the three triangle vertices, the $u$ vertices of the first arm from its root, then the two other leaves. A row specifies $u$, one of the squarefree moduli $P=210,2310,30030$, a residue $a\in[0,P-1]$, and a permutation of the $u+5$ offsets. The last two offsets are zero and $u+4$. For each edge, every prime dividing its nonzero offset difference divides $P$, and its endpoints at the representative $a$ are coprime. Thus the template works on the entire residue class, even when $a=0$ is taken as the arithmetic representative of a positive start. The listed classes cover every start, as checked by taking their least common multiple for each $u$. The numbers of rows are respectively $210,210,210,210,230,538$; all $1608$ rows are checked by \texttt{verify\_three\_arm\_triangles.py}. The proof uses the certificates, not the search procedure by which they were obtained.

Place the terminal-prescribed core on $[a+r-1,a+r+u+3]$ and extend its two unit arms outward by the preceding $r-1$ and following $s-1$ labels, respectively, as in Theorem~\ref{thm:triangle-unit-arm}. Every new edge has difference one. This establishes the assertion for arbitrary lengths.
\end{proof}

\begin{corollary}[Exact classification through order twenty-one]\label{cor:triangle-21}
For $r,s,t\ge1$ and $r+s+t+3\le21$, $T_{r,s,t}$ is uniformly prime if and only if at least one arm is odd.
\end{corollary}
\begin{proof}
Necessity is Theorem~\ref{uni:thm:evenarms}. If an odd arm has length at most eleven, use Theorem~\ref{thm:triangle-bounded-odd-arm}. Otherwise every odd arm has length at least thirteen. With two or more odd arms the order exceeds twenty-one. With just one odd arm, the other two are even and positive. Unless they both have length two, the order is at least $13+2+4+3=22$. The only remaining family is settled by Theorem~\ref{thm:triangle-two-two}.
\end{proof}

\subsection{Long paths at every vertex of an arbitrary core}

Let $H$ be a fixed nonempty finite simple graph with vertices $v_1,\ldots,v_m$. Attach one pendant path of length $r_i\ge1$ at each $v_i$, with all added vertices distinct, to form $H(\mathbf r)$. The path consisting of $v_i$ and its attached vertices has order $L_i=r_i+1$. Let $S=\{v_i:L_i\text{ is odd}\}$, the set of vertices with even-length attachments. The induced graph on the empty set has independence number zero.

\begin{proposition}[Independence number of a path-augmented core]\label{prop:path-corona-independence}
For all such attachments,
\[
 \alpha(H(\mathbf r))=\sum_{i=1}^m\left\lfloor\frac{L_i}{2}\right\rfloor+\alpha(H[S]).
\]
In particular, uniform primality requires $\alpha(H[S])\ge\lceil |S|/2\rceil$.
\end{proposition}
\begin{proof}
On an even-order path the independence bound is $L_i/2$. On an odd-order path, an independent set omitting its root has size at most $(L_i-1)/2$, and one including its root has size at most $(L_i+1)/2$. The included roots in $S$ form an independent subset of $H[S]$. Summing the bounds proves the upper inequality. Conversely choose a maximum independent subset of $H[S]$; in its blocks use the alternating independent set containing the root, and in every other block use the largest alternating independent set omitting the root. These sets together are independent, and their total size is the displayed expression. The order is $N=\sum_i L_i$, so $\lceil N/2\rceil=\sum_i\lfloor L_i/2\rfloor+\lceil |S|/2\rceil$. Apply Theorem~\ref{uni:thm:alpha}.
\end{proof}

\begin{theorem}[Comparable long pendant paths: exact independence criterion]\label{thm:comparable-path-coronas}
Fix a graph $H$ of order $m\ge1$, a real $R\ge1$, and $\varepsilon>0$. There is a constant $C_{R,\varepsilon}$ such that whenever
\[
 h=\min_i L_i\ge C_{R,\varepsilon}m^{2+\varepsilon},
 \qquad \max_i L_i\le Rh,
\]
the following conditions are equivalent:
\begin{enumerate}
\item $H(\mathbf r)$ is uniformly prime;
\item $\alpha(H(\mathbf r))\ge\lceil |V(H(\mathbf r))|/2\rceil$;
\item $\alpha(H[S])\ge\lceil |S|/2\rceil$.
\end{enumerate}
The threshold is independent of the translation and of the edge set of $H$.
\end{theorem}
\begin{proof}
Necessity and the equivalence of the last two conditions follow from Proposition~\ref{prop:path-corona-independence}. The polynomial sufficient bound is proved constructively in Theorem~\ref{thm:mixed-path-corona-poly} and Corollary~\ref{cor:mixed-path-corona-consequences} below. In particular, the comparable-length argument does not require an exponentially large period in the core order.
\end{proof}

Theorem~\ref{thm:comparable-path-coronas} applies to any fixed cactus core, including mixed cycle lengths and arbitrary branching, with attachments at every vertex. In particular, if all the paths have odd length, the set $S$ is empty and the criterion is automatic; if all the paths have even length, the criterion becomes $\alpha(H)\ge\lceil m/2\rceil$. The original cycles are preserved, since every attached edge is a bridge; in particular the resulting graph is again a cactus if $H$ is a cactus.

\subsection{A finite reduction for the three-arm triangle criterion}

\begin{theorem}[Three-arm triangles with all arms sufficiently long]\label{thm:triangle-long-arms}
There exists an absolute constant $H_0$ such that for arbitrary $r,s,t\ge H_0$, with no restriction on their ratio, $T_{r,s,t}$ is uniformly prime if and only if at least one of $r,s,t$ is odd.
\end{theorem}
\begin{proof}
Necessity is Theorem~\ref{uni:thm:evenarms}. Suppose the parity condition holds, and assume $r\le s\le t$. For the triangle core, the criterion of Theorem~\ref{thm:comparable-path-coronas} says exactly that the number of even arms is at most two: the induced subgraph on any nonempty subset of the triangle has independence number one. Use that theorem with $m=3,R=10001$, and increase $H_0$ as necessary in the following arguments.

If $s\le100r$ and $t\le100s$, the path orders are comparable within the stated ratio, so that theorem applies directly. If $s\le100r$ but $t>100s$, replace $t$ by $t_0\in\{r,r+1\}$ of the same parity. The resulting core is uniformly prime by the comparable-path theorem. Its order $M=r+s+t_0+3\le 3s+4$. The even increment $t-t_0>99s-1$ exceeds $\max\{193,16M\}$ for large $r$. Lengthen this arm by that increment using Theorem~\ref{thm:general-long-pendant} at its leaf.

Finally if $s>100r$, truncate both $s,t$ to $s_0,t_0\in\{r,r+1\}$ respectively of the same parities. The comparable-path theorem gives a uniformly prime core of order $M\le3r+5$. The two even increments $s-s_0,t-t_0$ both exceed $99r-1$. For large $r$ these exceed $M+CM^{0.525}$ with the constant $C$ in Corollary~\ref{cor:two-arm-all-lengths}. That corollary simultaneously lengthens both arms at their distinct leaves, without requiring their increments to be comparable. These cases exhaust the possible relative lengths.
\end{proof}

\begin{theorem}[Global finite reduction for three-arm triangles]\label{thm:triangle-global}
There is an absolute constant $N_0$ such that every three-arm triangle $T_{r,s,t}$ with $r,s,t\ge1$ and $r+s+t+3\ge N_0$ is uniformly prime if and only if at least one arm length is odd. Equivalently, any counterexample to the positive direction of the three-arm triangle criterion belongs to a finite set of triples.
\end{theorem}
\begin{proof}
The only-if direction holds at all orders by Theorem~\ref{uni:thm:evenarms}. Assume at least one length odd and order the arms $r\le s\le t$. By Theorem~\ref{thm:triangle-long-arms}, it suffices to consider $r<H_0$. Choose a constant $B>H_0+9+C(H_0+7)^{0.525}$, increasing it if necessary, where $C$ is the constant in Corollary~\ref{cor:two-arm-all-lengths}. If $s\ge B$, replace $s,t$ by $s_0,t_0\in\{1,2\}$ of the same respective parities. If either is one, the reduced triangle is uniformly prime by Theorem~\ref{thm:triangle-unit-arm}. Otherwise both are two and $r$ must be odd, so Theorem~\ref{thm:triangle-two-two} gives the same conclusion. The core order is at most $H_0+7$. The increments $s-s_0,t-t_0$ are even and at least $B-2$, which exceeds $M+CM^{0.525}$. Apply Corollary~\ref{cor:two-arm-all-lengths} to its two corresponding leaves.

Now $r<H_0$ and $s<B$. Set $D=\max\{194,16(H_0+B+4)+1\}$ and suppose $t\ge D$. If $t$ is odd, begin with $T_{r,s,1}$, uniformly prime by Theorem~\ref{thm:triangle-unit-arm}, and lengthen its unit arm by the even number $t-1$ using Theorem~\ref{thm:general-long-pendant}. Its core order is $r+s+4<H_0+B+4$. If $t$ is even, at least one of $r,s$ is odd. The two-arm triangle $T_{r,s}$ is uniformly prime by Theorem~\ref{uni:thm:twoarms}; attach the full even path of length $t$ at its unused triangle vertex by Theorem~\ref{thm:general-long-pendant}. Both cases satisfy that theorem's size hypothesis. Thus a possible counterexample must have $r<H_0$, $s<B$ and $t<D$. For example $N_0=\lceil3D+3\rceil$ is a sufficient absolute order cutoff. No claim of a sharp or computationally practical cutoff is made.
\end{proof}
The reduction is global, rather than a finite range depending on an unspecified arm: there is a single finite exceptional set for all three path lengths. 

\section{Multiple terminal paths and periodic core lifting}\label{nav:sec:many-terminal-paths}

We next remove the comparability hypothesis of Theorem~\ref{thm:comparable-path-coronas}. For this we use a closure theorem in which the number of attachment roots is arbitrary but fixed. As well as even paths at unrestricted roots, it permits odd paths when the relevant root labels can be chosen odd. The construction retains prescribed odd labels at any additional marked vertices.

\begin{lemma}[A movable split and parity-scheduled extensions]\label{lem:multi-path-schedule}
Fix a positive integer $q$ and $R\ge1$. There is a constant $B_{q,R}$ with the following property. Let $H$ have order $M\ge1$, let $v_1,\ldots,v_q$ be distinct specified vertices, and let $W\subseteq V(H)$. Attach disjoint paths of lengths $s_1,\ldots,s_q$, where
\[
 h=\min_i s_i\ge B_{q,R}(M+1),\qquad \max_i s_i\le Rh.
\]
If any $s_i$ is odd, order the paths so that $s_1$ is odd. Put $S=\sum_{i=2}^q s_i$ and $S_i=\sum_{2\le j<i}s_j$ for $2\le i\le q$. For $\epsilon\in\{0,1\}$ define
\[
 J_\epsilon=
 \{i\ge2:s_i\text{ odd},\ \epsilon+M+S_i\equiv0\pmod2\}
 \ \cup\ \{1:s_1\text{ odd},\ \epsilon+M+S\equiv0\pmod2\}.
\]
Suppose that on every interval of order $M$ starting in parity $\epsilon$, $H$ has a coprime labeling in which the vertices of
$W\cup\{v_i:i\in J_\epsilon\}$ receive odd labels. Then the augmented graph is uniformly prime, and on every interval it has a coprime labeling with every vertex of $W$ odd.
\end{lemma}
\begin{proof}
Write $N=M+\sum_i s_i$ and take an arbitrary label interval $I=[a,a+N-1]$. All constants in this proof may depend on $q,R$ but not on $H,M,h$ or $a$. Increase $B_{q,R}$ as necessary so that
\[
 h\ge128(q+1)(M+2),\qquad
 k=2\lfloor h/2000\rfloor\ge12,\qquad
 h/2000\le k\le h/1000.
\]
Since $N\le(qR+1)h$, we have $Q_k>2k^2>N-1$ for sufficiently large $h$, by~\eqref{eq:tadpole-primorial}. Call the unique multiple of $Q_k$ in $I$ exceptional if one exists, and denote it by $z$. We use reflection when convenient: label the signed reflected interval, shifting by a sufficiently large multiple of the even primorial period $\Pi_{<N}$ if necessary to make it positive, then undo the shift and negation. Coprimality, parity and exceptionality are unchanged, since primes dividing nonzero label differences are less than $N$ and $k<N$.

We use the following consequence of the prime number theorem throughout. If $\delta,K>0$ are fixed and an interval of differences in $[0,Kh]$ has length at least $\delta h$, it contains two distinct odd primes exceeding $\sqrt N$ for sufficiently large $h$, and also contains three distinct odd prime squares whose prime bases are less than $k$ and exceed $N^{1/3}$. To see this, trim to a subinterval of length at least $\delta h/2$ with lower endpoint at least $\delta h/4$. Prime counts there are $\gg_{\delta,K} h/\log h$, uniformly, by the prime number theorem on a compact range of positive multiples of $h$. The square-root interval has length $\gg_{\delta,K}\sqrt h$, with both endpoints positive constant multiples of $\sqrt h$, and therefore has $\gg_{\delta,K}\sqrt h/\log h$ primes. For large $h$ its primes lie in $(N^{1/3},k)$. The uniformity follows directly from the prime number theorem since all lower endpoints tend to infinity at the indicated scales.

\emph{An exceptional odd extreme when all lengths are even.} If all $s_i$ are even and $z$ is odd at an extreme of $I$, orient and translate so that $z=a$. Label the core on its first $M$ labels, respecting $W$. In this case $J_0=J_1=\varnothing$. If the label $z$ is used at one of the specified roots, place that root's arm first among the subsequent disjoint blocks of lengths $s_i$; otherwise use any order. Each arm block is even and neither of its endpoints is exceptional, hence is Hamiltonian by Theorem~\ref{thm:interval-hamiltonicity}. A root with label $z$ can be joined to its near block by a power-of-two jump: the interval of distances from $z$ to that block is $[M,M+s_i-1]$ and contains a power of two at least two since $s_i\ge M$ and $s_i\ge2$. Both labels are odd, so the edge is coprime. There is at most one such root because the specified roots are distinct.

For any other root with label $x\ne z$, let $D$ be the total order of arm blocks preceding its own block. Every jump of size in
\[
 [M+D+2k,D+s_i-2k]
\]
lands centrally in that block. This interval of differences has length at least $h-M-4k\ge h/2$, and its upper endpoint is at most $N$. Use the three prime squares $p^2$ supplied above. All their distinct prime bases divide $z$. They cannot all divide $x$, for then their product, greater than $N$, would divide the nonzero difference $x-z$. Choose one not dividing $x$. Its square gives a coprime jump to the block. In each Hamiltonian block start a path at the landing label by opening the cycle. This finishes the construction in this case.

\emph{A split arm and many disjoint core placements.} In every other case, if $z$ is an extreme label, reflect if necessary to make it the upper extreme. If all lengths are even this extreme exception is therefore even; if some length is odd, the split arm $s_1$ is odd. Otherwise take either orientation. Choose an even integer $L\in[h/8,h/4]$ and partition the interval in the following order:
\[
 \underbrace{L}_{\text{first piece of arm 1}},\quad M,\quad
 s_2,\ldots,s_q,\quad
 \underbrace{s_1-L}_{\text{second piece of arm 1}}.
\]
The block of length $M$ holds $H$. The two pieces of the first arm will be joined as a single path; all other arm blocks are unchanged. Because $L$ is even, the core starts with the full starting parity $\epsilon$. The start parities of the odd arm blocks and of the second piece of arm 1 are exactly those in the definition of $J_\epsilon$. The first piece is even.

There are common central-jump windows from any core label into the first piece (leftward) and into each other arm block (rightward), independent of $L$:
\begin{align*}
 I_1&=[M+2k,\lfloor h/8\rfloor-2k],\\
 I_i&=[M+S_i+2k,S_i+s_i-2k],\qquad 2\le i\le q.
\end{align*}
For example, a core label is $a+L+x$, $0\le x<M$; subtracting any member of $I_1$ lands in $[a+2k,a+L-1-2k]$, and adding a member of $I_i$ lands at distance at least $2k$ from each endpoint of the $i$th block. Every window has length at least $h/16$ for large $h$, and lies in $[0,N]$. Choose two distinct odd primes larger than $\sqrt N$ in each. For a given pair, a label divisible by both primes will be called bad for that pair. Each pair has at most one bad label in $I$, since their product exceeds $N-1$. Thus the union of bad labels for all $q$ pairs has cardinality at most $q$.

Take $3q+2$ even candidates for $L$ starting with the least even integer at least $h/8$, separated by the least even integer at least $M$. These lie in $[h/8,h/4]$: the separation is at most $M+1$, and the assumption $h\ge128(q+1)(M+2)$ supplies the required range. The corresponding core intervals are pairwise disjoint. At most $q$ choices have a bad label in the core. At most $2q$ choices put $z$ at a moving arm-block endpoint: the upper end of the first piece, the two ends of each of the $q-1$ whole arm blocks, and the lower end of the second piece are all affine functions of $L$ with coefficient one. The fixed lower endpoint is not exceptional; the fixed upper endpoint may be exceptional as described above. Exclude also the at most one choice having $z$ in the core. Thus at least one choice remains. If $z$ is absent the exceptional-label exclusions are unnecessary.

Label the selected core respecting $W\cup\{v_i:i\in J_\epsilon\}$. For each of the $q$ primary jumps there is a prime of its designated pair not dividing the corresponding root, since the entire core avoids all bad labels. Its landing label is central. The first piece is Hamiltonian, as it is even of order at least $k$ and neither endpoint is exceptional. All other whole arm blocks of even order are Hamiltonian for the same reason. A whole odd block starting odd is Hamiltonian; if it starts even, the root belongs to $J_\epsilon$ and the odd prime jump lands at an even central label. Theorem~\ref{thm:central-even-path} then supplies its path. This completes the arms numbered $2$ through $q$.

For the joining edge between the first and second pieces of arm 1, put $L_* =\lfloor h/4\rfloor$. A common central-jump window from any label of the first piece to the second piece is
\[
 I_*=[L_*+M+S+2k,N-L_*-2k].
\]
Indeed the second piece begins at $a+L+M+S$ and ends at $a+N-1$, whereas every label of the first piece is between $a$ and $a+L-1$. The displayed window has length at least $s_1-2L_*-4k\ge h/3$ and upper endpoint at most $N$. Select an odd prime $p_*$ from it, so $p_*>L_*$. Open a Hamiltonian cycle of the first piece at the primary landing label $y$. Its two distinct cycle neighbors give two possible terminal labels $w$ for the opened path. The prime $p_*$ cannot divide both terminal choices, since their difference is less than $L\le L_*$. Choose a terminal $w$ not divisible by $p_*$ and jump to $w+p_*$, centrally in the second piece.

If the second piece is even and its upper endpoint is not exceptional, it is Hamiltonian; if that upper endpoint is exceptional, it is even (this can occur only in the all-even case), so either central landing parity is allowed by Theorem~\ref{thm:central-even-path}. If the second piece is odd and starts odd, it is Hamiltonian. If it is odd and starts even, the split root has an odd label by the definition of $J_\epsilon$. Its primary odd-prime jump lands at even $y$. A coprime Hamiltonian cycle on an even-order interval alternates parity, since there are equally many even and odd labels and no two even labels are adjacent. Hence both choices for $w$ are odd, and the joining odd prime jump lands at an even central label. Theorem~\ref{thm:central-even-path} completes the second piece in this last case as well.

The concatenation of the two pieces has exactly $s_1$ new vertices and is a single pendant path at $v_1$. Other arms have their required orders. All assigned labels belong to disjoint blocks, every required edge is coprime, and $W$ retained its odd labels. Undo any orientation and period translation. The constants needed are functions only of $q,R$; by increasing $B_{q,R}$ they hold whenever $h\ge B_{q,R}(M+1)$. This proves the lemma.
\end{proof}

\begin{figure}[htbp]
\centering
\begin{tikzpicture}[x=.92cm,y=.88cm,font=\small,
 core/.style={draw=CoverInk,fill=CoverWash,rounded corners=2pt,minimum height=8mm},
 piece/.style={draw=CoverTeal,fill=CoverWash!55,rounded corners=2pt},
 arm/.style={draw=CoverInk,fill=white,rounded corners=2pt}]
\draw[piece] (0,1.2) rectangle (1.6,2.0);
\draw[core] (1.6,1.2) rectangle (3.0,2.0);
\draw[arm] (3.0,1.2) rectangle (4.85,2.0);
\draw[arm] (4.85,1.2) rectangle (6.7,2.0);
\draw[piece] (6.7,1.2) rectangle (9.4,2.0);
\node at (.8,1.6) {$L$};
\node at (2.3,1.6) {$H$};
\node at (3.925,1.6) {$s_2$};
\node at (5.775,1.6) {$\cdots,s_q$};
\node at (8.05,1.6) {$s_1-L$};
\draw[->,CoverTeal,thick] (1.95,1.23) to[bend left=21] (.9,1.23);
\draw[->,CoverTeal,thick] (2.45,1.2) to[bend right=23] (4.05,1.2);
\draw[->,CoverTeal,thick] (2.75,1.18) to[bend right=39] (5.85,1.18);
\draw[->,CoverInk,thick] (.50,2.04) to[out=28,in=150] (8.5,2.04);
\node[fill=white,inner sep=1pt] at (4.5,2.83) {$p_*$};
\draw[piece] (0,-.4) rectangle (2.6,.35);
\draw[core] (2.6,-.4) rectangle (4,.35);
\draw[arm] (4,-.4) rectangle (5.85,.35);
\draw[arm] (5.85,-.4) rectangle (7.7,.35);
\draw[piece] (7.7,-.4) rectangle (9.4,.35);
\node at (1.3,-.025) {$L'$};
\node at (3.3,-.025) {$H$};
\node at (4.925,-.025) {$s_2$};
\node at (6.775,-.025) {$\cdots,s_q$};
\node at (8.55,-.025) {$s_1-L'$};
\node[anchor=west] at (0,-.87) {$L'$ shifts the core and the whole-arm blocks but preserves their orders.};
\end{tikzpicture}
\caption[Movable split for simultaneous path extensions]{The core is shifted through disjoint candidate intervals by varying the even length of the first piece. A prime jump attaches each whole arm and the first piece; the two possible terminals of an opened cycle in the first piece permit the fixed joining prime $p_*$ into the last piece. Together the two pieces form arm 1. For one attachment there are no intervening whole-arm blocks.}
\label{fig:multi-path-split}
\end{figure}
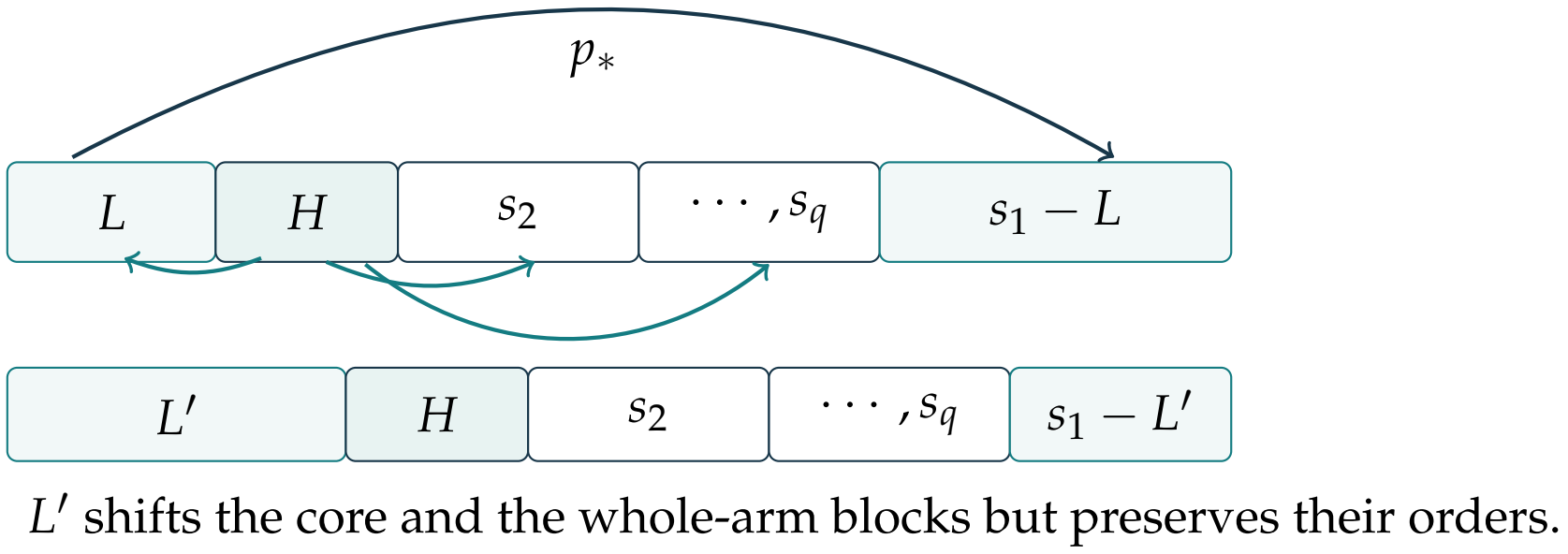

\begin{theorem}[Simultaneous long paths without length-ratio restrictions]\label{thm:multi-path-all-lengths}
For each integer $q\ge1$ there exists a constant $A_q$ as follows. Let $H$ be a uniformly prime graph of order $M$, let $v_1,\ldots,v_q$ be distinct specified vertices, and let $W\subseteq V(H)$ be simultaneously odd-accessible on every interval (that is, a labeling exists with every member of $W$ odd). Attach disjoint paths of lengths $s_i\ge A_q(M+1)$ at these vertices. If every $v_i$ whose path length is odd belongs to $W$, the augmented graph is uniformly prime and still has $W$ simultaneously odd-accessible. In particular, no odd-accessibility hypothesis is needed when all added path lengths are even.
\end{theorem}
\begin{proof}
For comparable lengths, the assertion is Lemma~\ref{lem:multi-path-schedule}: if odd paths occur, use one of them as the split path. Every root required in $J_\epsilon$ lies in $W$. If $W=\varnothing$, the existence of the core labelings is simply uniform primality.

Proceed by induction on $q$. For $q=1$ the comparable case applies with $R=1$. For $q\ge2$, let $A_* =\max\{1,A_1,\ldots,A_{q-1}\}$, set $D=4q(A_*+1)$ and $R=D^{q-1}$, and choose $A_q\ge\max\{A_*,B_{q,R}\}$. Sort the path lengths in nondecreasing order. If their ratio is at most $R$, apply the comparable case. Otherwise there is an adjacent gap $s_{l+1}>D s_l$, $1\le l<q$. First attach the smaller $l$ paths by induction; the resulting uniformly prime graph retains simultaneous odd access to $W$. Its order $M'$ is at most $M+l s_l$, hence $M'+1\le(q+1)s_l$ since $s_l\ge M+1$. All remaining lengths exceed $D s_l\ge A_*(M'+1)$. Their roots are the remaining distinct original vertices, and the odd-length roots still lie in $W$. Apply the induction hypothesis to these $q-l$ paths. Both steps preserve the simultaneous odd-accessibility property, completing the proof for arbitrary ratios.
\end{proof}

\begin{theorem}[Exact criterion for arbitrary long path coronas]\label{thm:path-coronas-no-ratio}
For each fixed order $m\ge1$ there exists $h_m$ such that for every graph $H$ of order $m$ and every choice of lengths $r_i\ge1$ with $\min_i(r_i+1)\ge h_m$, the graph $H(\mathbf r)$ of Proposition~\ref{prop:path-corona-independence} is uniformly prime if and only if
\[
 \alpha(H[S])\ge\lceil |S|/2\rceil,qquad
 S=\{v_i:r_i\text{ even}\}.
\]
No bound on the ratios of the lengths is needed, and $H$ itself need not be uniformly prime.
\end{theorem}
\begin{proof}
Necessity follows from Proposition~\ref{prop:path-corona-independence}. Write $L_i=r_i+1$ and order these block lengths so that $h=L_1\le\cdots\le L_m$. Let $A=\max\{1,A_1,\ldots,A_m\}$ and set $D=4(m+1)(A+1)$. Use Theorem~\ref{thm:comparable-path-coronas} with $R=2D^{m-1}$, taking $h_m$ at least its sufficient minimum.

If there is no adjacent gap $L_{l+1}>D L_l$, the original lengths satisfy the comparable hypothesis. Otherwise choose the first such gap. Keep $L_1,\ldots,L_l$ unchanged and shorten every later block to either $h$ or $h+1$ of the same parity as its original length. The new ratio is at most $2D^{m-1}$, and the set $S$ is identical. Consequently the truncated path corona is uniformly prime by Theorem~\ref{thm:comparable-path-coronas}. Its order is at most $M'=m(L_l+1)$, an upper bound satisfying $M'+1\le(2m+1)L_l$ for $h\ge2$. The required increases of the shortened path lengths are all even and exceed $(D-2)L_l\ge A(M'+1)$. The leaves of these shortened arms are distinct. Attach the remaining even extensions at these leaves by Theorem~\ref{thm:multi-path-all-lengths}, with $W$ empty. This recovers exactly the original graph, proving sufficiency. The threshold depends on $m$ only.
\end{proof}

In particular the independence obstruction is the only obstruction for every fixed cactus core (or any other fixed graph) with a sufficiently long pendant path at every vertex, independently of the relative lengths. The construction also preserves uniformly prime cores under sufficiently long even attachments at arbitrary distinct selected vertices, without requiring attachments at every vertex.

\subsection{Long paths at distinct cycle vertices}

We record first the corresponding independence formula when some vertices of the core have no attachments.

\begin{proposition}[Independence with arbitrary selected attachment roots]\label{prop:selected-arms-independence}
Let $H$ have order $m$. Attach paths of positive lengths $s_1,\ldots,s_q$ at specified vertices of $H$ (repeated roots are allowed here) with all new vertices disjoint. Let $O$ be the set of vertices receiving at least one odd-length path, and let $o$ be the number of odd-length paths, counting all attachments. The resulting graph $G$ satisfies
\[
 \alpha(G)=\sum_{i=1}^q\left\lceil\frac{s_i}{2}\right\rceil+\alpha(H-O).
\]
Hence a necessary condition for uniform primality is
$\alpha(H-O)\ge\lceil(m-o)/2\rceil$.
\end{proposition}
\begin{proof}
Fix the independent set $I$ selected among the original vertices. A path of even length $2d$ contributes at most $d$ new vertices to an independent set, whether its root is in $I$ or not, and this bound is attained in both cases. A path of odd length $2d+1$ contributes $d$ if its root lies in $I$ and $d+1$ otherwise. These maxima follow by alternating along the path with the first vertex forbidden precisely when the root is included. Thus the maximum over choices of $I$ is the sum of $\lceil s_i/2\rceil$ plus the maximum of the weight sum on $I$, giving each original vertex weight one minus the number of odd paths rooted there. Weights are one on $H-O$ and nonpositive on $O$, so this maximum is exactly $\alpha(H-O)$. The necessary inequality follows by comparing this formula to $\lceil(m+\sum_i s_i)/2\rceil$.
\end{proof}

\begin{theorem}[Cycles with long arms at distinct roots]\label{thm:cycle-three-odd-long}
For each fixed $q\ge1$ there is a constant $C_q$ such that the following holds for every cycle length $m\ge\max(3,q)$. Attach $q$ paths at arbitrary distinct vertices of $C_m$, each of length at least $C_q m$, with at most three of the path lengths odd. Then the resulting graph is uniformly prime if and only if
\[
 m\text{ is even, or at least one attached path has odd length}.
\]
In particular, for three distinct cycle roots all arm parities and all attachment distances are covered with a linear lower bound in the cycle length, regardless of the ratios of the arms.
\end{theorem}
\begin{proof}
If no path is odd and $m$ is odd, Proposition~\ref{prop:selected-arms-independence} excludes uniform primality because $\alpha(C_m)=(m-1)/2$. In the other cases the independence condition is automatic: if $O$ is empty and $m$ even use $\alpha(C_m)=m/2$; if $O$ is nonempty, $C_m-O$ is a union of paths, hence bipartite, with independence number at least $\lceil(m-|O|)/2\rceil$. The roots are distinct, so $|O|=o$.

We construct a uniformly prime seed consisting of the cycle and a bounded number of parity-matched path stubs, each of order $O(m)$ with absolute constants. Then we use simultaneous even extensions at the seed leaves and the remaining original roots. If $o=0$, the cycle is even. Use the tadpole with a length-two stub at any one of the prescribed roots; it is uniformly prime by Theorem~\ref{thm:tadpole-classification}. If $o=1$, use a length-one stub at that odd-arm root, again a uniformly prime tadpole for any $m$. If $o=2$, use two equal odd stubs at the two odd-arm roots. Choose their common odd length $b\ge\max\{402,16(m+2)+2\}$, the least odd integer meeting this bound. The resulting two-leaf unicyclic graph is uniformly prime by the explicit equal-arm case of Theorem~\ref{thm:balanced-two-leaf}, since its independence condition holds as just shown. The lengths are $O(m)$.

It remains to construct a seed for $o=3$. Use one of the three odd roots as the attachment of a length-one tadpole, a core $H=U_{m,1}$ of order $M=m+1$. At the other two odd roots add equal odd paths of length $b$, the least odd integer at least $B_{2,1}(M+1)$ from Lemma~\ref{lem:multi-path-schedule}. Call their roots $v_1$ (the split path) and $v_2$. We verify the parity hypotheses of that lemma with $W=\varnothing$.

For odd $m$, $M$ is even, so the required set $J_0$ consists only of $2$, while $J_1$ consists only of $1$. Corollary~\ref{cor:tadpole-odd-access}(1) supplies odd access to either single specified cycle vertex on both starting parities. Hence the lemma applies, irrespective of their cycle distances.

For even $m$, $M$ is odd, so $J_0=\{1\}$ and $J_1=\{2\}$. If all three odd-arm roots lie in the same bipartition class of the cycle, both $v_1$ and $v_2$ have even distance from the unit-arm root and Corollary~\ref{cor:tadpole-odd-access}(2) supplies the required odd accessibility. Otherwise two of the three roots lie in one bipartition class and the third in the other. Choose the unit-arm root and $v_1$ in the repeated class and $v_2$ in the other class. By Corollary~\ref{cor:tadpole-odd-access}(3) the tadpole has alternating cycle labels with its unit-arm root odd on even-start intervals and even on odd-start intervals. The vertex $v_1$ therefore has an odd label on even starts, and $v_2$ has an odd label on odd starts. These are exactly the required conditions. (No simultaneous odd access at both roots is needed.) Again Lemma~\ref{lem:multi-path-schedule} applies. The resulting seed with three odd arms of lengths $1,b,b$ is uniformly prime, and $b=O(m)$.

In every case the seed has order at most $c m$ and all its stub lengths are at most $c m$ for an absolute constant $c$. At each seeded root, extend at the leaf of its stub by the desired length minus the stub length. At every unseeded specified root the desired path has even length, so attach it directly to the cycle vertex. These $q$ vertices of the seed are distinct, and all new lengths are even (the stub lengths have the desired parities). Taking $C_q$ sufficiently large ensures that every new length is at least $A_q(M'+1)$, where $M'$ is the seed's order. Theorem~\ref{thm:multi-path-all-lengths} with $W=\varnothing$ completes the construction for every such choice of lengths and attachment distances. This proves sufficiency with a linear bound uniform in $m$.
\end{proof}

AbuGhneim and Abughazaleh~\cite{AbuGhneimAbughazaleh2027} study ordinary prime labelings for cycles with stars or two paths attached at every vertex. Theorem~\ref{thm:cycle-three-odd-long} concerns a different attachment pattern and uniform primality on every translated label interval.

The preceding theorem treats three-leaf unicyclic graphs whose three branches meet distinct cycle vertices, with no restriction on the length or parity of the cycle and no comparability assumption on the arms once the minimum arm bound is met. The remaining three-leaf forms include multiple attachments at one cycle vertex and branching outside the cycle.

\subsection{Explicit bounds for three distinct cycle roots}

The preceding constants can be made numerical for three attachments. Although the resulting cutoff is not small enough for exhaustive computation, it gives a single explicit absolute order bound for the triangle criterion and an explicit linear bound for general cycle lengths.

\begin{lemma}[Two numerical movable-split bounds]\label{lem:multi-path-numerical}
The conclusions of Lemma~\ref{lem:multi-path-schedule} hold under either of the following numerical conditions, with its same parity hypotheses:
\begin{enumerate}
\item $q=2$, $s_1=s_2=h$ odd, and $h\ge\max\{128000,384(M+2)\}$;
\item $1\le q\le3$, $\max_i s_i\le1225h$, and $h\ge\max\{10^{60},512(M+2)\}$.
\end{enumerate}
\end{lemma}
\begin{proof}
For item 1, use the split construction of Lemma~\ref{lem:multi-path-schedule} with $k=2\lfloor h/200\rfloor$. Then $h/200\le k\le h/100$, $k\ge12$ and $2k^2\ge h^2/20000>3h>N-1$, with $N=M+2h$. The candidate-placement condition is satisfied. The short and whole-arm windows both contain the interval
\[
 [h/32,\lfloor h/8\rfloor-2k]
\]
because $M+2k\le h/384+h/50<h/32$. The upper endpoint exceeds $h/30$ and the lower endpoint exceeds $\sqrt N$ and $3300$. Two applications of Lemma~\ref{lem:explicit-small-relative-prime} supply two primes in each, since $(126/125)^2h/32<h/30$. Allowing integer differences just means taking the primes in these real intervals. The bridge window has lower endpoint at most $(1+1/4+1/384+1/50)h<1.274h$, at least $h$, and upper endpoint at least $(2-1/4-1/50)h=1.73h$. The same prime interval lemma gives a joining prime within it. All first and second pieces retain the margins $2k$; the odd-extreme special case for all-even lengths is not needed. The rest of the split proof applies unchanged.

For item 2, use the original parameter $k=2\lfloor h/2000\rfloor$. The inequalities in Lemma~\ref{lem:multi-path-schedule} hold, including $Q_k>2k^2>N-1$ since $N\le3676h$ and $h\ge10^{60}$. Every primary window has length at least $h/16$; the bridge window has length at least $h/3$. For a window $[d,e]$ of length at least $h/16$ within $[0,N]$, put $x=\max(d,h/100)$. The remaining interval has length at least $21h/400$. Moreover $x>\sqrt N$, $x>4\cdot10^6$ and $\log x>100$. The explicit prime interval of Dusart~\cite[Proposition 6.8]{Dusart2010}, as used above, gives a prime in $(x,(1+1/250000)x]$; applying it twice gives two distinct primes in the original window, because
\[
 \bigl((1+1/250000)^2-1\bigr)N
 <\frac{3\cdot3676}{250000}h <\frac{21}{400}h.
\]
This also supplies the required bridge prime.

In the all-even odd-extreme case, the windows for square jumps have length at least $h/2$. Trim such a window $[d,e]$ to start at $d'=\max(d,h/4)$, leaving length at least $h/4$. At $x=\sqrt{d'}$ we have $\log x>65$ (use $\log10>2.2$ and $\log4<2$), and $x>4\cdot10^6$. Three successive applications of Dusart's bound give three distinct primes in $(x,(1+1/105625)^3x]$. Their squares are in the specified window because
\[
 \bigl((1+1/105625)^6-1\bigr)N
 <\frac{7\cdot3676}{105625}h<\frac h4.
\]
The prime bases exceed $N^{1/3}$, since $p^2>h/4$ implies $p^3>h^{3/2}/8>N$; and are less than $k$, since $p\le\sqrt N< h/2000\le k$. Thus all the prime and square-jump choices required in the earlier proof exist. This verifies item 2.
\end{proof}

\begin{corollary}[Explicit simultaneous three-even-path extension]\label{cor:explicit-three-even}
A uniformly prime graph of order $M\ge3$ remains uniformly prime after adjoining three even paths at three distinct specified vertices, of independently chosen lengths at least
\[
 \max\{10^{60},512(M+2)\}.
\]
\end{corollary}
\begin{proof}
Order the added lengths $s_1\le s_2\le s_3$. If $s_2\le35s_1$ and $s_3\le35s_2$, their ratio is at most $1225$, so apply Lemma~\ref{lem:multi-path-numerical}(2) with $W$ empty. If $s_2>35s_1$, first add the shortest even path by Theorem~\ref{thm:general-long-pendant}. Its new core has order $M+s_1\le17s_1/16$, and both other lengths exceed $16(M+s_1)$ and $3300$. Apply Corollary~\ref{cor:explicit-two-arm} to them. In the remaining case $s_3>35s_2$; add the two smaller paths first using that corollary. Their core has order $M+s_1+s_2\le33s_2/16$, and the largest length exceeds $16(M+s_1+s_2)$ and $193$. Add it by Theorem~\ref{thm:general-long-pendant}. These cases exhaust all ratios.
\end{proof}

\begin{corollary}[Explicit linear three-arm cycle bound]\label{cor:explicit-three-cycle}
For arbitrary distinct attachment vertices of a cycle of length $m\ge3$, the graph with three pendant paths of lengths $r,s,t\ge10^{61}m$ is uniformly prime if and only if the cycle is even or at least one of $r,s,t$ is odd.
\end{corollary}
\begin{proof}
Use the seeds in the proof of Theorem~\ref{thm:cycle-three-odd-long} for $q=3$. For three odd arms, instead of the unspecified comparable-path constant use two equal odd stubs of the least odd length
\[
 b\ge\max\{128000,384(m+3)\}.
\]
Lemma~\ref{lem:multi-path-numerical}(1) applies to the tadpole of order $m+1$ with the same parity scheduling verified there. All other seed lengths in the proof of Theorem~\ref{thm:cycle-three-odd-long} are also at most $50000m$; indeed the specified $b$ is at most $50000m$ since $m\ge3$. Thus the seed order $M'$ is at most $100002m$. The three remaining lengths are all even and at least $10^{61}m-50000m$, which exceeds both $10^{60}$ and $512(M'+2)$. Use Corollary~\ref{cor:explicit-three-even}. Necessity is the independence obstruction as before.
\end{proof}

\begin{corollary}[An explicit global triangle cutoff]\label{cor:triangle-numerical-cutoff}
Every graph $T_{r,s,t}$ with $r,s,t\ge1$ and $r+s+t+3\ge10^{65}$ is uniformly prime if and only if at least one of $r,s,t$ is odd.
\end{corollary}
\begin{proof}
Order the lengths $r\le s\le t$, and put
\[
 H_0=3\cdot10^{61},\qquad
 B=16(H_0+7)+3302,\qquad
 D=16(H_0+B+4)+194.
\]
If $r\ge H_0$, use Corollary~\ref{cor:explicit-three-cycle} with $m=3$. If $r<H_0$ and $s\ge B$, use the short seed from the proof of Theorem~\ref{thm:triangle-global}, replacing each of $s,t$ by one or two according to parity. The uniformly prime seed has order at most $H_0+7$, and the two even increments exceed $3300$ and $16(H_0+7)$, so Corollary~\ref{cor:explicit-two-arm} applies. If $r<H_0$, $s<B$ and $t\ge D$, use the one-long-arm step of that proof: the core has order at most $H_0+B+4$ and the even increment (either $t$ or $t-1$) meets the explicit bound of Theorem~\ref{thm:general-long-pendant}. The remaining triples have $t<D$, hence order less than $3D+3<10^{65}$. The last strict inequality follows immediately from the definitions of $H_0,B,D$. All-even triples remain excluded at every order by Theorem~\ref{uni:thm:evenarms}.
\end{proof}

\subsection{All three-leaf unicyclic forms with long terminal arms}

The preceding results settle distinct cycle attachments. We now allow the branches to share cycle vertices and to split outside the cycle. The relevant scale is the size of the unicyclic graph left after all three terminal arms have been removed.

\begin{lemma}[Repeated roots in the mixed movable split]\label{lem:repeated-root-schedule}
If at least one of the added path lengths is odd, the distinctness hypothesis on the vertices $v_i$ of Lemma~\ref{lem:multi-path-schedule} is unnecessary. Its parity schedule and conclusions remain valid with repeated roots. In particular, for $q=2$ or $3$ equal odd lengths $b$, the conclusion holds under the explicit bound
\[
 b\ge\max\{128000,512(M+2)\}
\]
with the same schedule $J_\epsilon$.
\end{lemma}
\begin{proof}
When an odd arm exists, the construction of Lemma~\ref{lem:multi-path-schedule} splits an odd arm, so the separate all-even odd-extreme case is never needed. The primary jump for each arm is to its own disjoint label block. Repeated roots cause no collision: if a root occurs twice, the primary landing labels are in different blocks. The exclusion of bad labels is a condition on the entire core interval and holds unchanged; every parity requirement in $J_\epsilon$ is simply imposed on the indicated core vertex, regardless of multiplicity. The rest of the proof is identical.

For the numerical equal-odd assertion use $k=2\lfloor b/200\rfloor$, so $b/200\le k\le b/100$, $N=M+qb<4b$ and $2k^2\ge b^2/20000>4b>N-1$. The placement hypothesis $b\ge128(q+1)(M+2)$ holds. The first-piece and first whole-arm windows contain $[b/32,b/30]$, as in Lemma~\ref{lem:multi-path-numerical}(1), using $M\le b/512$. For $q=3$ the additional whole-arm window is $[M+b+2k,2b-2k]$, with lower endpoint at most $(1+1/512+1/50)b<1.022b$ and upper endpoint at least $1.98b$. Two applications of Lemma~\ref{lem:explicit-small-relative-prime} give the required two odd primes in each window: $(126/125)^2b/32<b/30$ and $(126/125)^2(1.022)b<1.98b$. All these primes exceed $\sqrt N$ and the starting arguments exceed $3300$. The bridge window for $q=3$ has lower endpoint at most $(2+1/4+1/512+1/50)b<2.273b$ and upper endpoint at least $2.73b$; the same prime theorem gives its joining prime. For $q=2$ the earlier numerical calculation applies. All margins and parity conclusions of the movable-split proof therefore hold.
\end{proof}

\begin{proposition}[The terminal skeleton of a three-leaf unicyclic graph]\label{prop:three-leaf-skeleton}
Let $G$ be a connected unicyclic graph with exactly three leaves. For each leaf follow its path toward the cycle until first reaching a vertex of degree at least three, called the terminal root of that path. Delete the three terminal paths except for their roots. The resulting skeleton $H$ consists of a cycle of length $m$ and, possibly, one pendant stem of length $\ell\ge0$; write $D=m+\ell$. If $\ell=0$ the three terminal roots are cycle vertices and may coincide. If $\ell>0$, its stem end $y$ is the root of at least two of the terminal paths. When there is a third root $x\ne y$, it lies on the cycle or at a position of the stem strictly before $y$.

Writing $r,s,t$ for the terminal arm lengths, $o$ for their number of odd lengths, and $O\subseteq V(H)$ for the roots of the odd arms, one has
\[
 \alpha(G)=\left\lceil\frac r2\right\rceil+
 \left\lceil\frac s2\right\rceil+
 \left\lceil\frac t2\right\rceil+\alpha(H-O).
\]
Consequently independence-admissibility is equivalent to
$\alpha(H-O)\ge\lceil(D-o)/2\rceil$. In particular every such graph with all three terminal arms odd is independence-admissible.
\end{proposition}
\begin{proof}
Every off-cycle tree is rooted at its cycle vertex. At a noncycle vertex the number of children is its degree minus one; a branching vertex has at least two children, while a cycle root may have any number of off-cycle children. A rooted tree containing any noncycle branching vertex has at least two terminal leaves. With three leaves in total, there can be at most two noncycle branching vertices, and if there are two they lie on a single root-to-leaf chain (incomparable branching vertices would yield four or more leaves). If there are two comparable noncycle branching vertices, their common rooted off-cycle tree already has at least three leaves, by the rooted-tree identity $1+\sum_{v:\,\#\mathrm{children}(v)\ge2}(\#\mathrm{children}(v)-1)$. Therefore no other off-cycle tree can be nontrivial. After deleting the terminal paths the retained off-cycle vertices thus form a single path, if nonempty. Its last vertex must have at least two of the deleted arms as children; otherwise it would lie within a deleted terminal path. This proves the skeleton assertion and exhausts the root patterns. The same argument shows that the three terminal paths are internally disjoint and intersect only at possible common roots.

The independence formula follows from Proposition~\ref{prop:selected-arms-independence}, including repeated roots. For all three odd, if the skeleton is a cycle, deleting the nonempty set $O$ leaves a linear forest on $D-|O|\ge D-3$ vertices, with independence number at least $\lceil(D-3)/2\rceil$. If there is a stem, $y\in O$ and $O$ consists of $y$ alone or $y$ and $x$. If a cycle vertex is removed the remainder is a forest, hence bipartite, and has independence number at least half its order rounded up. Otherwise it is a union of paths and at most one shorter tadpole or cycle. A path on $n$ vertices has independence number $\lceil n/2\rceil$, and a tadpole or cycle has independence number at least $\lfloor n/2\rfloor$ by Corollary~\ref{cor:unicyclic-one-leaf} and the cycle formula. If the unique possibly nonbipartite component has order $n_0$ and the paths have orders $n_1,\ldots,n_j$, this gives $\alpha(H-O)\ge\lfloor n_0/2\rfloor+\sum_{i=1}^j\lceil n_i/2\rceil\ge\lfloor(n_0+\cdots+n_j)/2\rfloor$. The last inequality follows by writing each $n_i$ as twice an integer plus its parity (or repeatedly using $\lfloor a/2\rfloor+\lceil b/2\rceil\ge\lfloor(a+b)/2\rfloor$). Since at most two roots were deleted, $\alpha(H-O)\ge\lfloor(D-2)/2\rfloor=\lceil(D-3)/2\rceil$. This proves the final assertion.
\end{proof}

\begin{figure}[htbp]
\centering
\begin{tikzpicture}[x=1cm,y=1cm,font=\small,sk/.style={draw=CoverInk,thick},arm/.style={draw=CoverTeal,thick},root/.style={circle,fill=CoverInk,inner sep=2.3pt},leaf/.style={circle,fill=CoverTeal,inner sep=1.8pt}]
\begin{scope}[xshift=-2.5cm,yshift=1.75cm]
\draw[sk] (0,0) circle (.65);
\foreach \a/\b in {90/90,210/210,330/330}{
 \draw[arm] (\a:.65)--(\b:1.30);
 \node[root] at (\a:.65) {};
 \node[leaf] at (\b:1.30) {};
}
\node at (0,-1.65) {(a) Distinct cycle roots};
\end{scope}
\begin{scope}[xshift=2.65cm,yshift=1.75cm]
\draw[sk] (-.72,0) circle (.65);
\draw[sk] (-.07,0)--(.9,0);
\node[root] at (.9,0) {};\node[above] at (.9,0) {$y$};
\foreach \a in {45,0,-45}{
 \draw[arm] (.9,0)--++(\a:.85) node[leaf]{};
}
\node at (.3,-1.65) {(b) A common branch};
\end{scope}
\begin{scope}[xshift=-2.5cm,yshift=-2.0cm]
\draw[sk] (-.6,0) circle (.65);
\draw[sk] (.05,0)--(1.1,0);
\draw[arm] (-.6,.65)--(-.6,1.22) node[leaf]{};
\node[root] at (-.6,.65) {};\node[left] at (-.6,.65) {$x$};
\node[root] at (1.1,0) {};\node[above] at (1.1,0) {$y$};
\foreach \a in {40,-40}{\draw[arm] (1.1,0)--++(\a:.75) node[leaf]{};}
\node at (.15,-1.1) {(c) Singleton on the cycle};
\end{scope}
\begin{scope}[xshift=2.65cm,yshift=-2.0cm]
\draw[sk] (-.85,0) circle (.65);
\draw[sk] (-.2,0)--(1.25,0);
\node[root] at (.45,0) {};\node[below] at (.45,0) {$x$};
\node[root] at (1.25,0) {};\node[above] at (1.25,0) {$y$};
\draw[arm] (.45,0)--(.45,.85) node[leaf]{};
\foreach \a in {40,-40}{\draw[arm] (1.25,0)--++(\a:.75) node[leaf]{};}
\node at (.3,-1.1) {(d) Singleton on the stem};
\end{scope}
\end{tikzpicture}
\caption[Terminal skeletons with three leaves]{The terminal arms (teal) are removed except for their roots, leaving the cycle and stem (dark). In (b) or (c) the stem may have length zero; in (c) the singleton root may be the cycle attachment of the stem. In (d) the singleton lies strictly inside the stem. Subdividing any displayed segment permits arbitrary lengths.}
\label{fig:three-leaf-skeleton}
\end{figure}
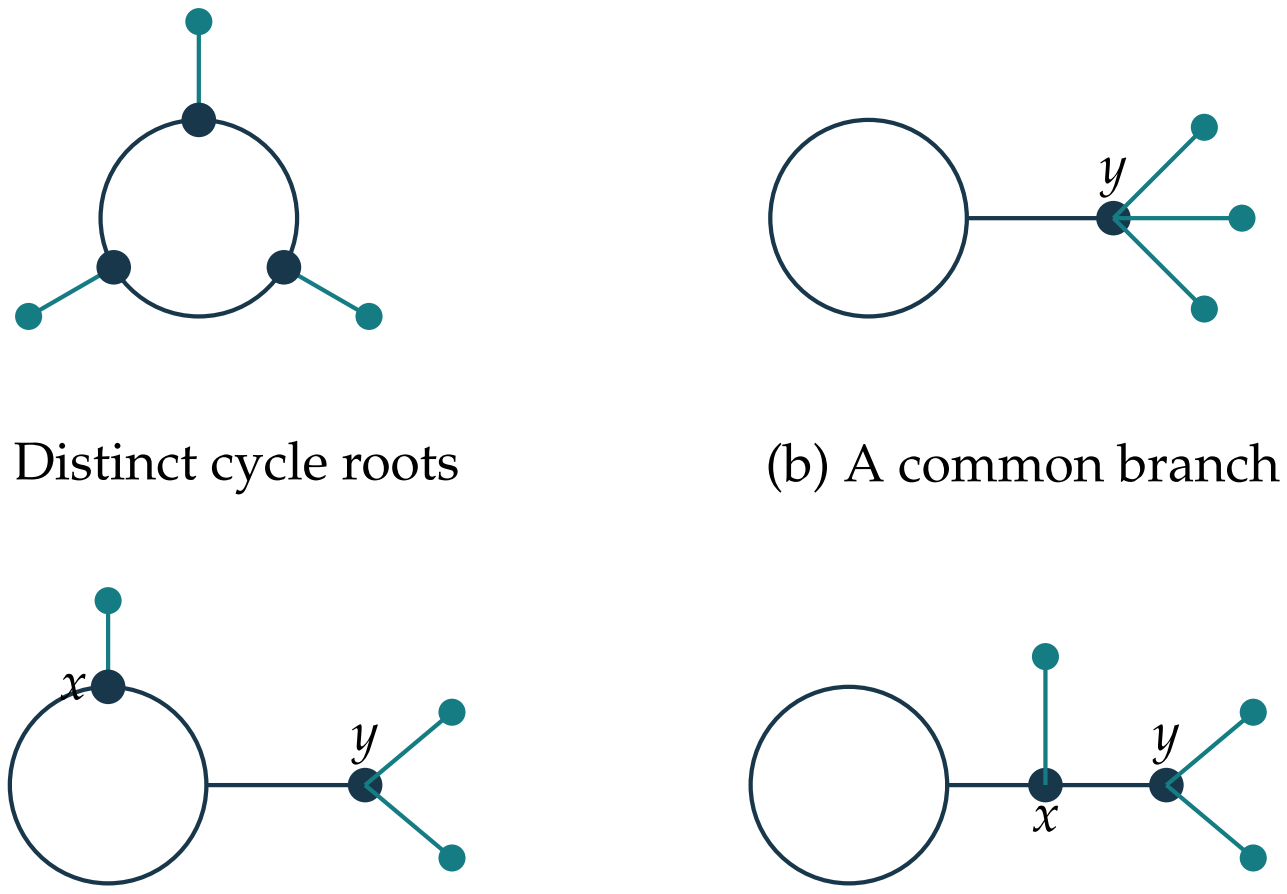

We shall need three odd-accessibility facts for a small seed with two odd arms at the stem end. Use $u$ for its cycle root, and number the stem positions $1,\ldots,\ell$, with $y$ at position $\ell$.

\begin{lemma}[Odd access to cycle vertices in odd-cycle odd-stem seeds]\label{lem:odd-stem-marked-cycle}
If $m$ and $\ell$ are odd, then in $F_{m,\ell;1,1}$ every specified cycle vertex is odd-accessible on both starting parities.
\end{lemma}
\begin{proof}
The seed has even order. Orient the full interval by reflection to start odd, and put the cycle on its first $m$ labels $[a,c]$, with $c=a+m-1$ odd. For $\ell\ge3$, by reflecting Lemma~\ref{lem:odd-cycle-access}, choose a coprime cycle whose sole odd--odd edge is incident to its attachment label, which is odd and coprime to $c+1$. Label the first $\ell-1$ stem vertices consecutively by $c+1,\ldots,c+\ell-1$. Assign the branch label $c+\ell+1$ and the two unit leaves $c+\ell,c+\ell+2$. The jump to the branch has difference two between odd labels; the other two edges are consecutive.

If $\ell=1$, the branch has label $c+2$ and leaves $c+1,c+3$. We must arrange that some odd cycle label incident to an odd--odd edge is coprime to $c+2$. For $m=3$ take $c$. For $m\ge5$, if $[a,c-1]$ is Hamiltonian, insert $c$ into its special boundary edge $\{c-2,c-1\}$; take the attachment label $c$. Otherwise $[a+1,c]$ is Hamiltonian, by the same endpoint argument as in Lemma~\ref{lem:odd-cycle-access}; insert $a$ in the edge $\{a+1,a+2\}$. The odd--odd edge has endpoints $a,a+2$, with respective differences $m+1,m-1$ from $c+2$. If $Q_{m-1}\mid a$, take $a+2$: each odd prime dividing $m-1$ is below $m-1$ and does not divide $a+2$. Otherwise $Q_{m-1}\mid c-1=a+m-2$. For an odd prime dividing either of the two respective differences and the corresponding endpoint, reduction modulo that prime forces it to divide three; all the odd prime factors of $m+1$ and $m-1$ are below $m-1$ for $m\ge5$. Since $m+1$ and $m-1$ cannot both be divisible by three, at least one of $a,a+2$ is coprime to $c+2$. Use that endpoint as the attachment. This gives the claimed cycle in every case.

In an odd cycle labeled on an odd-start interval with its unique odd--odd edge incident to the odd attachment, one of the two cycle directions gives an odd label to any specified vertex at a given cyclic distance: this is the parity argument of Corollary~\ref{cor:tadpole-odd-access}(1). The seed's cycle root may therefore be placed at the chosen endpoint and the specified vertex made odd. Undo reflection to obtain the assertion on both starting parities.
\end{proof}

\begin{lemma}[Odd access to an internal odd stem position]\label{lem:odd-cycle-even-stem-marked}
Let $m$ be odd, let $\ell\ge2$ be even, and let $x$ be the stem vertex at an odd distance $j$ from the cycle root, $1\le j<\ell$. Put $D=m+\ell$. There is an odd integer $b\le700D$ such that the uniformly prime seed $F_{m,\ell;b,1}$ has $x$ odd-accessible on every odd-start interval.
\end{lemma}
\begin{proof}
Choose $b=2^p-1\ge\max\{1000,64(D+1)\}$ minimally. Then $b<2\max\{1000,64(D+1)\}+1\le700D$ since $D\ge5$. By the complete fork classification (Corollary~\ref{cor:all-common-and-stem}), the seed is uniformly prime: its cycle is odd, stem even, and both arms odd.

Take an arbitrary odd-start interval of its order $N=D+b+1$, with both extremes odd. Begin with the odd cycle block ending at the odd label $c=a+m-1$, using its endpoint as cycle root. Give stem positions $i<j$ labels $c+i$. Leave the even-start odd block
\[
 J=[c+j,c+j+b-1]
\]
for the long arm. Give stem positions $j\le i<\ell$ labels $c+i+b$, leaving another single label $c+\ell+b$ for the unit arm; give $y$ label $c+\ell+b+1$, the upper extreme. The edge crossing $J$ has difference $b+1=2^p$ between odd labels. The last stem edge crosses the omitted single even label by a difference two between odd labels, and the unit arm edge to that label is consecutive. In particular $x=c+j+b$ is odd. All other edges of the stem and cycle are already coprime.

Write $d=\ell-j$ and $k=2\lfloor b/32\rfloor$. We have $k\ge12$ and $Q_k>2k^2>N-1$ since $k\ge b/32$ and $N\le65b/64$. Choose two distinct odd primes exceeding $\sqrt N$ in
\[
 [d+2+2k,d+b+1-2k].
\]
For completeness, the integer $B=\max\{\lceil\sqrt N\rceil,d+2+2k\}$ is at most $b/5$: $d<D\le b/64$, $2k\le b/8$, and $b\ge1000$. Two successive applications of Bertrand's postulate give primes in $(B,2B)$ and $(2B,4B)$, below the upper endpoint since $4B\le4b/5$ and $b-2k\ge7b/8$. Either prime, if coprime to the branch label, gives a landing at distance at least $2k$ from both endpoints of $J$. The same construction on the signed reflected interval has its branch at the other full extreme, with the same positive difference window. As the two extreme labels are distinct and the product of the two primes exceeds $N$, at least one orientation has a branch label coprime to one of the primes. Both signed intervals start odd. Use that prime's odd jump from the odd branch label into $J$; its landing is central even. Theorem~\ref{thm:central-even-path} gives a Hamiltonian path of $J$ starting there. This labels the long arm and completes the seed, retaining the required odd label at $x$. All labels have been used exactly once.
\end{proof}

\begin{lemma}[Opposite-color access on an even cycle with odd stem]\label{lem:even-cycle-odd-stem-marked}
Let $m\ge4$ be even and $\ell\ge1$ odd. In $F_{m,\ell;1,1}$ every vertex of the cycle--stem skeleton at odd distance-parity from the cycle root is odd-accessible on odd-start intervals. Distance-parity here refers to the bipartition of the even cycle and its stem.
\end{lemma}
\begin{proof}
Start with the tadpole $U_{m,\ell+2}$, whose tail has odd length and whose order is odd. On an odd-start interval Corollary~\ref{cor:tadpole-odd-access}(3) supplies constructions with alternating labels on cycle and tail, with the root even. In the end-cycle constructions the entire tail is consecutive. If both end blocks fail, use the odd signed jump $d$ of the tadpole proof; the refinement in the proof of Lemma~\ref{lem:even-leaf-tadpole} ensures $d\le (m+\ell+2)-3$ while keeping it odd, except when $m=4,\ell=1$. Indeed the adjustments there for $t=m-1$ and for $m=4$ with even $D=C-a\ge12$ use odd jumps of exactly the required reduced range; all other choices already satisfy it. With $t=\ell+2$, the jump is between tail positions $d-m$ and $d-m+1$, counted outward from the cycle root. The bound $d\le m+t-3$ ensures it is not in the last two edges. Thus in all nonspecial cases those last two edges are consecutive, and the vertex $y$ at position $\ell$ is odd, because the entire labeling alternates and the cycle root is even. Replace the last two tail vertices by unit leaves at $y$, using the same labels: their differences from $y$ are one and two, the latter between odd labels. The altered graph is exactly $F_{m,\ell;1,1}$. Every skeleton vertex of the opposite bipartition class from the cycle root retains its odd label.

For the exceptional pair $(m,\ell)=(4,1)$, there are no nonterminal stem vertices; by symmetry any specified opposite-color cycle vertex is its neighbor in cyclic order. In the order of four cyclic vertices beginning at the attachment, then $y$ and its two leaves, take offset permutations
\[
 (0,2,6,1;4,3,5),\qquad (0,4,6,5;2,1,3).
\]
On odd starts $a$ the first works if $a\not\equiv4\pmod5$, and the second works when $a\equiv4\pmod5$. The only non-dyadic nonconsecutive differences are five with smaller offsets one and zero, respectively; dyadic differences join odd labels. Directly all edges are coprime, and the specified second cycle vertex receives an odd label. This covers the special case.
\end{proof}

\begin{theorem}[All three-leaf unicyclic graphs with long terminal arms]\label{thm:three-leaf-long-terminal}
Let $G$ be a connected unicyclic graph with exactly three leaves, with terminal skeleton $H$ of order $D$ and terminal arm lengths $r,s,t$ as in Proposition~\ref{prop:three-leaf-skeleton}. If
\[
 \min(r,s,t)\ge 10^{61}D,
\]
then $G$ is uniformly prime if and only if $\alpha(G)\ge\lceil |V(G)|/2\rceil$. Equivalently, with $o,O$ as in that proposition, the criterion is $\alpha(H-O)\ge\lceil(D-o)/2\rceil$. There are no restrictions on length ratios, stem positions or cycle attachment distances.
\end{theorem}
\begin{proof}
Necessity is universal. We establish sufficiency by finding a uniformly prime seed with the same terminal arm parities when the arm is present, with each positive reserved arm length at most $50000D$. A missing even arm can be attached directly later. All remaining extensions will be even and at distinct vertices, to which Corollary~\ref{cor:explicit-three-even} applies. We first construct the seeds.

\emph{At least one even arm.} Delete one such arm, retaining its root. The remaining graph has two leaves; removing the even arm preserves independence-admissibility by Proposition~\ref{prop:selected-arms-independence}. Shorten each of the two remaining terminal arms to the least positive length of its original parity at least $B(D)=\max\{3302,16(D+2)+2\}$. This also preserves independence-admissibility by the same formula. In the two-leaf form, its cycle--stem size is at most $D$, and each of its two arm lengths is at least its reserved terminal length (a formerly branching vertex may now lie inside an arm). The bound $B(D)$ in Theorem~\ref{thm:finite-reduction-two-leaf} therefore ensures that this seed is uniformly prime. Its two reserved lengths are at most $B(D)+1\le50000D$.

\emph{Three odd arms.} By Proposition~\ref{prop:three-leaf-skeleton} these graphs are all independence-admissible. If the three roots are distinct cycle vertices, the result follows directly from Corollary~\ref{cor:explicit-three-cycle}, with $D=m$.

Suppose first all three roots coincide, at $y$, with stem length $\ell$ possibly zero. Use the uniformly prime seed $F_{m,\ell;1,1}$, covered by Corollary~\ref{cor:all-common-and-stem}. The branch $y$ is necessarily odd on every even-start interval of this seed, and on both starting parities when $D$ is even. Indeed, if $y$ receives an even label, its two leaves receive odd labels. The even-label independent set then has size at most $1+\alpha(H-N_H[y])\le\lceil D/2\rceil$, where $N_H[y]$ is the closed neighborhood of $y$ in the skeleton. The inequality follows because the remaining graph is a shorter tadpole or a path of order at most $D-2$, with independence number at most $\lceil(D-2)/2\rceil$. But an even-start interval of the seed's order $D+2$ has $\lceil D/2\rceil+1$ even labels; the same count holds on odd starts when $D$ is even. Thus the odd-accessibility needed by Theorem~\ref{thm:general-long-pendant} is available, whether the seed order is even or odd. Add a third odd arm of least odd length $b\ge\max(193,16(D+2))$, obtaining a uniformly prime seed of lengths $1,1,b$, all within the stated bound.

It remains to consider two distinct roots, one ($x$) receiving a single odd arm and one ($y$) receiving two. If a stem exists its end is $y$; write $u$ for the cycle attachment of the stem, and for $\ell=0$ put $u=y$. We treat the parities of $m,\ell$, and, for a marked stem vertex $x$, its position $j<\ell$ counted from the cycle root $u$.

\emph{Even stem: $\ell$ even.} Begin with $U_{m,\ell+1}$, with the initial unit arm at $y$, and put $M=D+1$. This tadpole is uniformly prime for every $m$. If $m$ is odd, the tail is odd and its consecutive construction with odd cycle root gives $y$ odd on both starts. A marked cycle vertex has odd access on both starts by Corollary~\ref{cor:tadpole-odd-access}(1); a marked stem vertex at even distance from $u$ also has odd access on both starts by the same construction. Thus when $x$ is on the cycle or at an even stem position, use two equal odd extensions at $x,y$ with $W=\varnothing$ in Lemma~\ref{lem:repeated-root-schedule}: since $M$ is even, $J_0=\{2\}$ and $J_1=\{1\}$. Each required vertex is individually odd-accessible, so no simultaneous accessibility of two roots is required. Choose their common odd length least odd at least $\max\{128000,512(M+2)\}$. This gives the desired seed.

If $m$ is odd and $x$ is at an odd internal stem position, instead use Lemma~\ref{lem:odd-cycle-even-stem-marked}: the seed $F_{m,\ell;b,1}$ is uniformly prime with $x$ odd-accessible on odd starts. Its order $D+b+1$ is odd. Theorem~\ref{thm:general-long-pendant} attaches an odd stub at $x$ of least odd length at least $\max\{193,16(D+b+1)\}$. This completes the seed. The length bound $b\le700D$ guarantees the new stub is less than $50000D$.

For even $m$ (still $\ell$ even), the tadpole $U_{m,\ell+1}$ has odd order. By the alternating labelings of Corollary~\ref{cor:tadpole-odd-access}(3), any specified skeleton vertex $x$ is odd-accessible on at least one starting parity: the root changes parity between the two starting parities, and all edges alternate. The vertex $y$ is odd-accessible on both, by Lemma~\ref{lem:even-leaf-tadpole} if $\ell\ge2$ (it is the predecessor of the leaf), or Corollary~\ref{cor:tadpole-odd-access}(2) if $\ell=0$. For two equal odd additions the schedule is $J_0=\{1\}$, $J_1=\{2\}$. Order the roots $x,y$ to use $x$ in its available parity and $y$ in the other. Lemma~\ref{lem:repeated-root-schedule} gives the same equal-stub construction. All scheduled stub lengths in this paragraph and above are at most $50000D$.

\emph{Odd stem, odd cycle.} Here $D$ is even. Start with the two-unit-arm seed at $y$, of even order $D+2$, uniformly prime by the complete fork classification. If $x$ is on the cycle, Lemma~\ref{lem:odd-stem-marked-cycle} gives odd access to $x$ on both starts. If $x$ is at an even internal stem position, orient the interval to start odd and use the first cycle block in Theorem~\ref{thm:all-positive-stem-endcycle}. The cycle root has odd label and the consecutive internal stem labels give $x$ odd parity; reflection gives both starts. Attach an odd stub at $x$ by Theorem~\ref{thm:general-long-pendant} of least odd length at least $\max(193,16(D+2))$.

If $x$ is at an odd internal position $j$, use instead a different two-unit-arm seed, with one leaf at $x$ and one at $y$. In the odd-start orientation put the cycle first, ending at odd $c$, with attachment label $c$. Give stem positions $i<j$ labels $c+i$, and positions $j\le i\le\ell$ labels $c+i+1$. Give the leaf at $x$ label $c+j$, and the leaf at $y$ label $c+\ell+2$. The jump at position $j$ has difference two between odd labels; both leaf edges are consecutive, as are all other stem edges. The branch $y$ has odd label $c+\ell+1$. This is a uniformly prime two-leaf seed with $y$ odd-accessible on both starts by reflection (its order is even). Attach the second odd arm at $y$ using Theorem~\ref{thm:general-long-pendant} as before. The added stub length is again at most $50000D$.

\emph{Odd stem, even cycle.} The tadpole $H=U_{m,\ell}$ now has odd order $D$, and bipartition classes are well-defined on the skeleton. If $x$ lies in the same class as $u$, use three equal odd stubs directly on this tadpole, ordered with split root $y$, first whole-arm root $y$, and second whole-arm root $x$. For odd $M=D$ and these odd lengths the schedule is $J_0=\{3\}$ and $J_1=\{1,2\}$. On even starts use the alternating construction of Corollary~\ref{cor:tadpole-odd-access}(3) with $u$ odd, so $x$ is odd. On odd starts $u$ is even, and $y$ is odd because its stem is odd. Thus the repeated root $y$ supplies both required odd labels on this parity (the two requirements are on the same vertex). Lemma~\ref{lem:repeated-root-schedule} applies, with equal odd length least odd at least $\max\{128000,512(D+2)\}$. This gives all three required stubs.

If $x$ lies in the opposite class, use the seed $F_{m,\ell;1,1}$, uniformly prime by the complete fork classification. Its order $D+2$ is odd, and Lemma~\ref{lem:even-cycle-odd-stem-marked} supplies odd access to $x$ on odd starts. Attach an odd stub at $x$ of least odd length at least $\max(193,16(D+2))$ by Theorem~\ref{thm:general-long-pendant}. The seed lengths satisfy the same bound. This finishes all cases.

Every constructed seed has order $M'\le150001D$, and every present terminal arm has the desired parity and length at most $50000D$. At each present arm's leaf attach the remaining even increment to reach the desired terminal length. If an even arm was deleted in the first case, attach its entire even length at its original root. These three roots of the extensions are distinct: the present arms have distinct leaves, and a deleted arm's root is a retained skeleton vertex, not one of those leaves. The hypothesis gives all increments at least $10^{61}D-50000D>\max\{10^{60},512(M'+2)\}$. Apply Corollary~\ref{cor:explicit-three-even}. The resulting graph is precisely $G$, proving sufficiency in every structural and parity case.
\end{proof}

\begin{corollary}[Long three-arm forks at a single branch]\label{cor:three-common-parity}
For three long arms at a common branch, with the cycle--stem skeleton of order $D=m+\ell$ and the minimum arm bound of Theorem~\ref{thm:three-leaf-long-terminal}, the graph is uniformly prime precisely in the following cases:
\begin{enumerate}
\item the cycle is even;
\item the cycle is odd, all arms even, and the stem is odd;
\item the cycle is odd, exactly one arm odd, and the stem is even;
\item at least two arms are odd.
\end{enumerate}
Here a stem of length zero is even.
\end{corollary}
\begin{proof}
If all arms are even, $O$ is empty and
$\alpha(H)=\lfloor m/2\rfloor+\lceil\ell/2\rceil$ by the cycle and tadpole formulas. This meets the condition $\alpha(H)\ge\lceil D/2\rceil$ exactly in the first two cases. If $o\ge1$ and $\ell>0$, removing the common root leaves the tadpole with stem $\ell-1$, whose independence number is $\lfloor m/2\rfloor+\lfloor\ell/2\rfloor$. If $\ell=0$, the remainder is a path of $m-1$ vertices, with independence number $\lfloor m/2\rfloor$, the same formula. For $o=1$ comparing with $\lceil(D-1)/2\rceil$ gives even cycle or even stem; for $o=2,3$ the bound $\lfloor m/2\rfloor+\lfloor\ell/2\rfloor\ge\lceil(D-o)/2\rceil$ always holds. Use Theorem~\ref{thm:three-leaf-long-terminal}.
\end{proof}

This result establishes the independence criterion for three-leaf unicyclic graphs in the entire regime where the three terminal arms are long relative to the terminal skeleton. In contrast to a fixed-cycle assertion, the sufficient bound is linear in the skeleton order and applies also when stem lengths and cycle length grow. The cases with short terminal arms, particularly when the skeleton itself grows, require further analysis.

\subsection{Periodic core lifting and short terminal arms}

A contiguous core need not be uniformly prime for movable-block constructions to work. A single suitably chosen congruence class of starts is enough, provided that for an even-order core it also accommodates an odd exceptional exterior label. This observation permits absorption of fixed short arms without verifying a complete period of starts.

\begin{lemma}[Explicit two-factor jumps at an odd exceptional start]\label{lem:periodic-even-jumps}
Let $q\in\{1,2,3\}$, put
\[
 (H_1,H_2,H_3)=(128000,10^7,10^{10}),
 \qquad (B_1,B_2,B_3)=(300,8000,800000).
\]
Suppose $h\ge H_q$, $M\le h/512$, $h\le s_i\le35^{q-1}h$, and $N=M+\sum_i s_i$, with $\min_i s_i=h$. Set $k=2\lfloor h/200\rfloor$. Then $Q_k>N-1$. If $z,x$ lie in an interval of order $N$ with $Q_k\mid z$ and $0<|x-z|<M$, every integer difference window $[d,e]\subseteq[1,N-1]$ of width $e-d\ge h-M-4k$ contains an odd integer coprime to $x$.
\end{lemma}
\begin{proof}
We have $h/200\le k\le h/100$, $N<3676h$, and in the cases $q=1,2$ the better bounds $N\le(1+1/512)h$ and $N<37h$ hold (for $q=2$ one length equals $h$). For $h\ge128000$,
$\max\{100,2\lceil\log(2N)\rceil\}\le h/200\le k$: it suffices to check $2(\log(7352h)+1)\le h/200$ at $128000$ and use monotonicity of the difference. Lemma~\ref{lem:strong-primorial-k} therefore proves the assertion about $Q_k$.

Write $R=|x-z|$ and $B=\max\{B_q,\lceil h^{1/4}\rceil\}$. Choose four distinct odd primes exceeding $B$. For $B\ge3300$ they can all be taken at most $2B$ by four applications of Lemma~\ref{lem:explicit-small-relative-prime}. For $q=1$ and $B=300$ use $307,311,313,317$; for $300<B<3300$, four applications of Nagura's theorem give primes below $3B$. Their product exceeds $h\ge R$, so some such prime $p$ does not divide $R$. All these primes are less than $k$: for $q=1$, $B=300$, the four fixed primes are less than $k\ge640$, and in the other cases $3B<h/200$ throughout the respective ranges. Also $N/p<k$, since $p>B_q$ and $N/k$ is at most $200(1+1/512)$, less than $7400$, or less than $735200$, respectively.

We choose a positive integer $j\in[d/p,e/p]$ coprime to $2R$. Then $j<k$, $p<k$, and every odd prime factor of the odd integer $pj$ divides $z$ but not $R$. Thus $pj$ is coprime to $x$.

For the existence of $j$, let $w=\omega_{\rm p}(2R)$. Inclusion--exclusion in a consecutive run of $L$ integers counts at least $L/(w+1)-2^w$ integers coprime to $2R$, using $\prod_{p\mid 2R}(1-1/p)\ge1/(w+1)$. It suffices that the number of integers in the quotient interval exceed $(w+1)2^w$. Its length in integers is at least
\[
 (e-d)/p-1>0.95h/p-1.
\]
Since $2R<h/256$, the following small-scale bounds suffice:
\begin{center}
\begin{tabular}{c|c|r|r}
$q$ & range of $h$ & upper bound for $(w+1)2^w$ & lower bound for $0.95h/p-1$\\\hline
1 & $[128000,10^6]$ & $192$ & $201$\\
1 & $[10^6,10^8]$ & $448$ & $1582$\\
2 & $[10^7,10^8]$ & $448$ & $592$\\
3 & $[10^{10},10^{12}]$ & $5120$ & $5936$
\end{tabular}
\end{center}
Here the bounds for $w$ follow from the products of the first six, seven and ten primes, respectively ($30030,510510,6469693230$); $B=B_q$ in these ranges.

In the remaining ranges use
\[
 (w+1)2^w\le 5(2R)^{1/4}(1+\log_2(2R))
 <\tfrac54 h^{1/4}(1+\log_2 h).
\]
The factor $5$ follows by multiplying $2/p^{1/4}$ for the primes $p<16$ (their product is $30030$); every later factor is at most one. For $q=1$ we have $p\le3.03\max(300,h^{1/4})$; for $q=2,3$ we have $p\le2.02\max(B_q,h^{1/4})$, from $\lceil h^{1/4}\rceil\le1.01h^{1/4}$. Hence the quotient lower bounds exceed
\[
 \begin{cases}
 0.31\min(h/300,h^{3/4})-1,&q=1,\\
 0.47\min(h/B_q,h^{3/4})-1,&q=2,3.
 \end{cases}
\]
These exceed $\frac54h^{1/4}(1+\log_2 h)$ at $h=10^8$ for $q=1,2$ and $h=10^{12}$ for $q=3$. After division by $h^{1/4}$ each of the powers $h^{3/4},h^{1/2}$ divided by $1+\log_2h$ increases on the stated ranges, and the subtracted $h^{-1/4}$ decreases. Thus the inequalities hold thereafter. This completes the choice of $j$ and the proof.
\end{proof}

\begin{theorem}[Even-path lifting from a periodic core]\label{thm:periodic-even-extensions}
Let $H$ have order $M\ge3$, and let $P$ be an even squarefree integer. Suppose there is a residue $b$ modulo $P$ such that $H$ admits a coprime labeling on every positive interval of order $M$ starting at $b\pmod P$. Require $b$ to be even when $M$ is odd, and $b=P/2$ when $M$ is even.
For $1\le q\le3$ attach even paths at $q$ distinct specified vertices, of independently chosen lengths satisfying
\[
 \min_i s_i\ge \max\{H_q,512(M+P+2)\},
 \qquad (H_1,H_2,H_3)=(128000,10^7,10^{10}).
\]
The resulting graph is uniformly prime. In particular, a uniformly prime core satisfies the hypotheses with $P=2$.
\end{theorem}
\begin{proof}
First assume adjacent ratios of the $q$ lengths in increasing order are at most $35$, so the largest length $S$ is at most $35^{q-1}h$, where $h$ is the smallest. Use $k$ and $N$ as in Lemma~\ref{lem:periodic-even-jumps}. Let $I=[a,C]$ be the full interval and $z$ its unique multiple of $Q_k$, if any. We may reflect a signed interval and translate by the primorial period, as in Lemma~\ref{lem:multi-path-schedule}. All periodic core conditions also hold for signed intervals of the specified starts: translate to a positive interval by a sufficiently large multiple of $P$ and of the primorial period for order $M$.

\emph{The exceptional odd exterior case with $M$ even.}
If $z$ is an odd endpoint of $I$, orient to put $z=a$. Since $P$ is squarefree even and $k>P$ by the hypotheses, $z\equiv P/2\pmod P$. Use the core on the first $M$ labels with its available labeling. Place the even arms in consecutive blocks after the core. If one root has label $z$, place that arm first. Its distance interval $[M,M+s_i-1]$ contains a power of two; the dyadic jump from the odd root joins an odd label, and its even block is Hamiltonian. For every other root $x$ the distance from $x$ to $z$ is between $1$ and $M-1$. Regardless of block order, if $T_i$ is the total length of the preceding whole blocks then the central window is
\[
 [M+T_i+2k,T_i+s_i-2k].
\]
Its width is at least $h-M-4k$; use Lemma~\ref{lem:periodic-even-jumps} to join that arm by an odd coprime jump. No block endpoint is exceptional, so every even block is Hamiltonian. Open the cycle at the landing label. This completes this exterior case.

\emph{The ordinary configuration.}
If $z$ is an endpoint, orient it to be the upper endpoint. If $M$ is even, orient the interval to start odd (compatible with this exterior convention, since an odd exceptional exterior was already handled); the required residue $b=P/2$ is odd. For $M$ odd retain the even residue $b$, with either orientation. In particular the lower extremity of the full interval is not exceptional.

Choose the split arm to be a longest arm, of length $S$ (number it first); order the other lengths nondecreasingly and let $T$ be their sum. For a prefix length $L\in[S/8,S/4]$ lay out consecutive blocks of sizes
\[
 L,\ M,\ s_2,\ldots,s_q,\ S-L .
\]
Choose $L\equiv b-a\pmod P$. If $M$ is even then $a,b$ are odd so both split pieces are even and the upper extreme is even. If $M$ is odd and $a$ even, both pieces are even and the upper extreme is even. If $M$ is odd and $a$ odd, both split pieces are odd and start odd, since all unsplit lengths are even and $M$ is odd. In all cases the first piece and the unsplit blocks are Hamiltonian unless an even block has an exceptional endpoint. The last piece is Hamiltonian unless it has an exceptional even endpoint, in which case either central landing parity is permitted by Theorem~\ref{thm:central-even-path}.

For each primary jump choose a pair of distinct odd primes exceeding $\sqrt N$ in the common central windows
\[
 [M+2k,\lfloor S/8\rfloor-2k],
 \qquad [M+T_i+2k,T_i+s_i-2k]\quad(2\le i\le q),
 \quad T_i=\sum_{2\le j<i}s_j.
\]
For the first window, $x_0=\max(M+2k,\lceil\sqrt N\rceil,3300)\le S/32$: use $N<4S$, $S\ge128000$, and $M+2k<0.022S$. Its upper endpoint exceeds $S/30$. The two primes follow from $(126/125)^2 S/32<S/30$. For each other window, $T_i\le s_i$, and
$\lceil\sqrt N\rceil\le0.17h$, using $N<3676h$ and $h\ge128000$. Thus the corresponding maximum of the lower endpoint, $\lceil\sqrt N\rceil$, and $3300$ is at most $T_i+0.17s_i$. After two prime-interval applications it is below $T_i+0.18s_i<T_i+s_i-2k$. Finally, letting $L_*=\lfloor S/4\rfloor$, select an odd joining prime $p_*$ in
\[
 [L_*+M+T+2k,N-L_*-2k].
\]
Its lower endpoint is at most $T+0.272S$ and at least $3300$, and its upper endpoint is at least $T+0.73S$. Since $T\le2S$, one prime-interval application suffices, and $p_*>L_*$.

There are $3q+2$ candidates for $L$ in the required congruence class: take the first integer in that class at least $S/8$, then step by $P\lceil M/P\rceil$. The step makes all core intervals disjoint. These candidates stay below $S/4$, since the first displacement is at most $P$ and the total displacement at most $P+(3q+1)(M+P)\le11(M+P+2)<S/8$. As in Lemma~\ref{lem:multi-path-schedule}, each primary prime pair excludes at most one label divisible by both primes, hence at most one candidate core. At most $2q$ candidates put $z$ at a moving block boundary, and at most one puts it in the core. The number $3q+2$ leaves a candidate avoiding every exclusion.

Label the core in the selected class. Each root can make its designated coprime prime jump, centrally into its own block (leftward for the first piece, rightward for other arms). The first piece is Hamiltonian, including the odd-start odd case. Open its cycle at its landing label; the two possible terminal labels differ by less than $L\le L_*<p_*$. Choose one not divisible by $p_*$ and jump to the central label in the second piece at distance $p_*$. The second piece is Hamiltonian, or has the exceptional even endpoint described above and admits the required central path. Concatenating the split pieces and opening every whole block completes all the demanded even paths. Signed orientation and translation can now be undone.

For $q\ge2$ and arbitrary ratios order the lengths $s_{(1)}\le\cdots\le s_{(q)}$. If $s_{(2)}>35s_{(1)}$, use the one-arm case just proved for the shortest path. Its new uniformly prime core has order $M+s_{(1)}\le17s_{(1)}/16$; the remaining lengths exceed $16(M+s_{(1)})$ and $3300$. Apply Theorem~\ref{thm:general-long-pendant} or Corollary~\ref{cor:explicit-two-arm}, as appropriate. Otherwise, if $q=3$ and $s_{(3)}>35s_{(2)}$, apply the two-arm case first, giving a uniformly prime core of order at most $33s_{(2)}/16$. The last path exceeds $16$ times that order and $193$, so the same single-path theorem applies. Otherwise adjacent ratios are at most $35$, as treated above. The one- and two-arm cases in this induction use the smaller constants $H_1,H_2$. No accessibility condition is imposed at the distinct roots.
\end{proof}

\begin{corollary}[A smaller linear three-leaf cutoff]\label{cor:three-leaf-smaller-cutoff}
The conclusion of Theorem~\ref{thm:three-leaf-long-terminal} holds under the substantially smaller hypothesis
\[
 \min(r,s,t)\ge \max\{10^{10}+50000D,77000000D\}.
\]
\end{corollary}
\begin{proof}
Use exactly the parity-matched seeds in the proof of Theorem~\ref{thm:three-leaf-long-terminal}, including the distinct-root seeds of Corollary~\ref{cor:explicit-three-cycle}. Every reserved arm is of length at most $50000D$ and the seed order $M'$ is at most $150001D$. The cores are uniformly prime, so use $P=2$ in Theorem~\ref{thm:periodic-even-extensions}. The three distinct-root even increments are at least $10^{10}$ and at least $(77000000-50000)D\ge512(M'+4)$ for $D\ge3$. In particular the simpler sufficient bound $10^{10}D$ also applies. Therefore the extension yields the desired graph. Necessity is unchanged.
\end{proof}

\begin{theorem}[Two long arms, at least one even]\label{thm:two-long-one-even}
Let $G$ be a connected unicyclic graph with exactly three leaves, with terminal skeleton order $D$. Write the lengths of its arms as $r,s,t$, where $s$ is even. Suppose
\[
 \min(s,t)\ge\max\{20000,1200(D+r+1)\}.
\]
There is no lower bound on $r$ other than $r\ge1$. Then $G$ is uniformly prime if and only if $\alpha(G)\ge\lceil |V(G)|/2\rceil$.
\end{theorem}
\begin{proof}
Remove the even arm of length $s$, retaining its root. This preserves independence-admissibility by Proposition~\ref{prop:selected-arms-independence}. The remaining graph has two leaves. Put $X=D+r+1$ and shorten the $t$-arm to the least positive length $b$ of its parity at least $\max(1000,64X)$. In the remaining two-leaf graph the cycle--stem size is at most $D$, and its arm containing the original $r$-arm and its cycle--stem skeleton together have order at most $D+r$: any formerly branching skeleton vertices suppressed in the two-leaf description lie either on the retained cycle--stem skeleton or on its arms. The other effective arm is at least $b$. Theorem~\ref{thm:all-longer-arm} therefore gives uniform primality of this parity-preserving seed. Its order is $M=D+r+b$. (If the effective arm containing $b$ has additional skeleton vertices, this only decreases the order available for the other arm and skeleton.)

We have $b\le\max(1001,64X+1)$. For $X\le15$, $b+16M=17b+16(X-1)\le17241<20000$. For $X\ge16$, it is at most $17(64X+1)+16(X-1)=1104X+1<1200X$. The same bound $\max(20000,1200X)$ exceeds $b+3300$. Hence the even increment $t-b$ and the even length $s$ are each at least $\max(3300,16M)$. Their two attachment vertices in the seed are distinct, since one is a retained skeleton root and the other is a terminal leaf. Corollary~\ref{cor:explicit-two-arm} completes the proof. Necessity is universal.
\end{proof}

\begin{proposition}[Small periodic seeds for all three-leaf shapes]\label{prop:small-periodic-three-leaf-seeds}
Every independence-admissible connected unicyclic graph with exactly three leaves and order $M\le20$ has a coprime labeling on a residue class of starts satisfying the core hypothesis of Theorem~\ref{thm:periodic-even-extensions}, with $P\in\{210,2310\}$. One may take $P=210$ for all but five of the enumerated profiles.
\end{proposition}
\begin{proof}
This is a finite certificate assertion. We describe the enumeration and its exact checks. Number the cycle vertices $0,\ldots,m-1$ cyclically, followed by the stem vertices $m,\ldots,m+\ell-1$, with the stem attached at cycle vertex $0$. If $\ell=0$, allow roots $(0,x,y)$ with $0\le x\le y<m$ (rotation and permutation of the arms suffice). If $\ell>0$ put $D=m+\ell$ and allow roots $(D-1,D-1,x)$ for every $0\le x<D$. These descriptions exhaust the skeleton types by Proposition~\ref{prop:three-leaf-skeleton}. For every choice of positive arm lengths with $D+r+s+t\le20$, keep precisely the profiles satisfying
$\alpha(H-O)\ge\lceil(D-o)/2\rceil$ in that proposition. There are $142596$ profiles before this test and $134322$ retained profiles; repetitions under automorphisms are allowed.

The certificate files give offsets, a starting value $a$, and the period $P$. The file \texttt{three\_leaf\_even\_seed\_20.csv} contains all $134322$ retained profiles, with $a$ even and $P=210$. The companion file \texttt{three\_leaf\_odd\_exception\_\allowbreak seed\_20.csv} contains all $83208$ retained even-order profiles, with $a=P/2$, of which $83203$ have $P=210$ and five have $P=2310$. For odd-order cores use the first file and for even-order cores the second. For each row, the verifier reconstructs the graph, tests that the offsets are a permutation of $0,\ldots,M-1$, verifies $\gcd(a+d_u,a+d_v)=1$ on every edge $uv$, and checks that every prime factor of $|d_u-d_v|$ divides $P$. Thus every indicated labeling works throughout the claimed residue class, not merely on the displayed interval. Its independent enumeration of all profiles and computation of the skeleton independence numbers establish coverage. These are exact checks in \texttt{verify\_periodic\_three\_leaf.py}, supplied together with the certificate generators and files. No uniform-primality claim for the seeds themselves is used.
\end{proof}

\begin{corollary}[Short-arm absorption from bounded seeds]\label{cor:short-arms-periodic-seeds}
Let $G$ be a connected unicyclic graph with exactly three leaves. Suppose that reducing $q\in\{1,2,3\}$ of its terminal arms to positive lengths of their original parities produces a graph of order at most $20$, leaving the other terminal arms unchanged. If every removed even increment has length at least
\[
 \begin{cases}
 1.2\cdot10^6,&q=1,\\
 10^7,&q=2,\\
 10^{10},&q=3,
 \end{cases}
\]
then $G$ is uniformly prime if and only if $\alpha(G)\ge\lceil |V(G)|/2\rceil$. For every seed covered with period $210$, the one-arm threshold is only $128000$.
\end{corollary}
\begin{proof}
The truncated graph is independence-admissible whenever $G$ is, by Proposition~\ref{prop:three-leaf-skeleton}. Apply Proposition~\ref{prop:small-periodic-three-leaf-seeds} to it and adjoin the even increments at the distinct leaves using Theorem~\ref{thm:periodic-even-extensions}. Indeed $512(20+2310+2)=1193984<1.2\cdot10^6$, and $512(20+210+2)=118784<128000$. Necessity is universal.
\end{proof}

In particular this settles every admissible sufficiently long one-arm family for which the skeleton and the other two arms together have order at most $18$: the long arm can be reduced to length one or two of its own parity. It also covers two arbitrarily long arms of either parity with one fixed short arm when the reduced order is at most twenty. In contrast to the full long-terminal-arm theorem, no lower bound is imposed on those short arms.

\begin{corollary}[A reduced absolute triangle cutoff]\label{cor:triangle-reduced-global}
For $r,s,t\ge1$ with $r+s+t+3\ge10^{13}$, the graph $T_{r,s,t}$ is uniformly prime if and only if at least one of $r,s,t$ is odd.
\end{corollary}
\begin{proof}
Repeat the proof of Corollary~\ref{cor:triangle-numerical-cutoff} with
\[
 H_0=10^{10}+150000,\qquad
 B=16(H_0+7)+3302,\qquad
 D_0=16(H_0+B+4)+194.
\]
For $r\ge H_0$ (ordering the arms as before) use Corollary~\ref{cor:three-leaf-smaller-cutoff} with terminal skeleton of order three. For $r<H_0$ and $s\ge B$ the same two-short-stub construction is uniformly prime, and Corollary~\ref{cor:explicit-two-arm} extends its two stubs. If $r<H_0$, $s<B$, and $t\ge D_0$, the same one-long-arm argument uses Theorem~\ref{thm:general-long-pendant}. The remaining triples have order less than $3D_0+3<10^{13}$. The all-even obstruction still applies independently of order.
\end{proof}

\subsection{Noncontiguous cores and the eventual pendant-path criterion}

A periodic labeling of a contiguous seed is not necessary for long pendant extensions. We now distribute the core labels among separated pairs and construct a coprime cycle on the labels left between the pairs. This leads to an exact eventual criterion for a single long path, even for a core which is not uniformly prime. The only additional obstruction, beyond independence, occurs at a smooth odd exterior label when the core has even order.

\begin{lemma}[Joining cycles across a two-label omission]\label{lem:punctured-cycle-join}
Let $x,x+1$ be omitted from an interval, with the two neighboring blocks ending at $x-1$ and beginning at $x+2$. Suppose these blocks have coprime spanning cycles containing their respective boundary edges $\{x-2,x-1\}$ and $\{x+2,x+3\}$. If
\[
 x\not\equiv1\pmod3,\qquad x\not\equiv2\pmod5,
\]
the cycles can be joined to a single coprime spanning cycle on their union, preserving all boundary edges at the exterior ends different from the two deleted edges. The new cycle contains the edge $\{x-1,x+2\}$.
\end{lemma}
\begin{proof}
Delete the two indicated boundary edges and join their endpoints by $\{x-1,x+2\}$ and $\{x-2,x+3\}$. Their differences are three and five, respectively, and the stated residues ensure coprimality. The union of the two opened paths and the new edges is one cycle. This operation may be iterated over disjoint intervening pairs, provided the two boundary edges of each block are distinct.
\end{proof}

\begin{lemma}[Separated pairs for a distributed core]\label{lem:puncture-pair-selection}
Fix integers $M\ge1$ and $B\ge1$. In an integer interval of order $N$, prescribe at most $M+1$ pairwise disjoint candidate intervals, each of order at least $N/(20(M+1))$, and a common parity for the pair starts $x$. Assume that the triples $[x-1,x+1]$ for choices in different candidate intervals are disjoint and contained in the full interval. In each candidate interval exclude at most ten possible starts. Put
\[
 k=2\left\lfloor\frac{N}{2000(M+1)}\right\rfloor .
\]
If $N$ is sufficiently large in terms of $M,B$, one can choose one start in each candidate interval such that:
\begin{enumerate}
\item the even member of $\{x,x+1\}$ is divisible by three, $x\equiv1\pmod5$, and $x-1,x,x+1$ are all indivisible by every prime $7\le p\le Y$, where $Y\ge\max(7,B)$ may be chosen depending only on $M,B$;
\item no odd prime $p>Y$ divides members from two different triples;
\item if there is an integer $z$ in the full interval divisible by $Q_k$, and at most $M$ fixed labels $z+d$ in that interval with $1\le d\le B$ disjoint from all triples, then no odd prime $p>Y$ divides both a fixed label and a triple member.
\end{enumerate}
The threshold for $N$ can be bounded by $\exp(C_B(M+1)^4)$ for fixed $B$, and by $\exp(\exp(C(M+1)))$ when $B\le2^{4M+2}$, with an absolute $C$.
\end{lemma}
\begin{proof}
Choose $Y\ge\max(7,B)$ sufficiently large. The prescribed parity and the condition at three fix one residue modulo six; at five fix the residue one. For each prime $7\le p\le Y$ discard the residues $0,1,-1$. With $P=\prod_{p\le Y}p$ the density of admissible starts is
\[
 \delta=\frac1{30}\prod_{7\le p\le Y}(1-3/p)>0.
\]
The Chinese remainder theorem gives this density exactly on full periods, and Mertens' product estimate gives $\delta\asymp(\log Y)^{-3}$ with absolute constants. Indeed the ratio between $1-3/p$ and $(1-1/p)^3$ is $1+O(p^{-2})$ for $p\ge7$, so the product of these ratios is bounded above and below by positive constants. Once the minimum candidate length $D$ exceeds $4P$ and $\delta D$ is sufficiently large, each interval of order $D_i\ge D$ has at least $\delta D_i/4$ permitted starts after the finite exclusions.

Choose the starts independently and uniformly among their permitted values. For a prime $p>Y$, the probability that at least one of the three labels in a particular triple is divisible by $p$ is at most
\[
 \frac{12}{\delta}(1/p+1/D).
\]
Distinct labels in the full interval have common prime divisors at most $N-1$. Thus, by independence, the probability of any conflict of type 2 is bounded by
\[
 \frac{144(M+1)^2}{\delta^2}
 \left(\frac1{Y-1}+\frac{2(1+\log N)}D+\frac{N}{D^2}\right).
\]
Here we may sum over all integers to bound the reciprocal-square and reciprocal-prime sums. Choose $Y$ so that the first term including its prefactor is less than $1/4$, possible since $\delta^{-2}=O((\log Y)^6)$. The other two terms tend to zero as $N$ grows for fixed $M,B$.

For type 3 take $N$ large enough that $k>Y$. If $Y<p<k$, then $p\mid z$ but $p\nmid d$, since $d\le B\le Y$. Hence only primes $p\ge k$ can cause a type 3 conflict. The sum of their probabilities, over all pairs of a fixed label and a triple, is at most
\[
 \frac{12M(M+1)}{\delta}\,\pi(N)
                 \left(\frac1k+\frac1D\right)
 \ll \frac{(M+1)^3}{\delta\log N},
\]
using the elementary prime-counting upper bound $\pi(N)\ll N/\log N$ and the lower bounds for $D,k$. This tends to zero. The sum of the conflict probabilities is less than one for sufficiently large $N$, giving a simultaneous choice.

For the stated uniform bounds, one may choose $Y=c_B(M+1)^4$ rounded upwards in the fixed-$B$ case, with $c_B$ sufficiently large to dominate $B$ and make the reciprocal-square contribution less than $1/4$ for every $M$. Use $\log P=O(Y)$, $\delta^{-1}=O((\log Y)^3)$, and $D\ge N/(20(M+1))$. The remaining requirements, including the bound for type 3, hold for $\log N\ge C_B(M+1)^4$ after enlarging $C_B$: in particular $(M+1)^3(\log(M+2))^3=O((M+1)^4)$. For $B\le2^{4M+2}$ instead choose $Y$ of size $\exp(c(M+1))$ with sufficiently large absolute $c$; the same estimates hold for $\log N\ge\exp(C(M+1))$. These choices also ensure $Q_k>N-1$ for large enough constants by Lemma~\ref{lem:strong-primorial-k}. This proves both the existence and the bounds.
\end{proof}

For a graph $H$ of even order $M$ and a vertex $v$, consider the following alternative:
\begin{equation}\label{eq:eventual-even-criterion}
\begin{aligned}
 &\exists\ I\subseteq V(H)\text{ independent},\quad |I|=M/2,\quad v\notin I,\\
 &\text{or}\\
 &\exists\ I\subseteq V(H)\text{ independent},\quad |I|=M/2,\\
 &\hspace{8mm}\exists\ w\notin I,\quad |N_H(w)\cap I|\le1.
\end{aligned}
\end{equation}
Here $N_H(w)$ denotes the open neighborhood, not a label interval.

\begin{theorem}[Exact eventual even-path attachment criterion]\label{thm:eventual-even-attachment}
Let $H$ be any nonempty finite simple graph of order $M$, and $v$ any specified vertex. Let $H_v(s)$ be obtained by adjoining a path of even positive length $s$ at $v$. There is a threshold $F(M)$ independent of the edges of $H$ and the choice of $v$ such that, for even $s\ge F(M)$, $H_v(s)$ is uniformly prime if and only if
\[
 \alpha(H)\ge\lceil M/2\rceil,
\]
and, when $M$ is even, condition~\eqref{eq:eventual-even-criterion} holds. Both conditions are necessary for every positive even $s$. One may take $F(M)\le\exp(\exp(C(M+1)))$ for an absolute constant $C$. For cores of maximum degree at most a fixed $\Delta$ one may take $F(M)=\exp(C_\Delta(M+1)^4)$, rounding the threshold upwards if necessary.
\end{theorem}
\begin{proof}
For even $s$, Proposition~\ref{prop:selected-arms-independence} gives
$\alpha(H_v(s))=\alpha(H)+s/2$. Necessity of the independence condition follows. Suppose $M$ is even and the first alternative of~\eqref{eq:eventual-even-criterion} fails. Then $\alpha(H)=M/2$ whenever the independence condition holds, since otherwise removing $v$ from a maximum independent set would leave at least $M/2$ vertices. Write $N=M+s$, and use the interval starting at the odd integer $Q_N$. In any labeling the even labels in the core must form an independent set $I$ of size $M/2$: the even path can contain at most $s/2$ even labels. Hence $v\in I$. On the appended path the labels must alternate, beginning odd and ending even, since the first new label is odd and exactly half its $s$ labels are even. In particular each odd-labeled new vertex has two even-labeled neighbors, counting the root for the first new vertex. The exterior odd label $Q_N$ is coprime to just one even label of the interval, namely $Q_N+1$: every larger odd difference is divisible by an odd prime less than $N$. Thus this label must occur at a core vertex $w\notin I$ with at most one neighbor in $I$. This proves necessity of the second alternative if the first fails.

We now prove sufficiency. In the given full interval $[a,C]$ of order $N=M+s$ take
$k=2\lfloor N/(2000(M+1))\rfloor$ as in Lemma~\ref{lem:puncture-pair-selection}. Take $N$ sufficiently large in terms of $M$ that all the bounds of that lemma apply and $Q_k>N-1$. Call the unique multiple of $Q_k$ in the interval exceptional, denoted by $z$ if present. We may negate and reverse the interval: signed reflection preserves every coprimality condition and parity.

\emph{Ordinary layout and pair placement.}
For the moment exclude the case $M$ even, $z$ an odd exterior label, and no independent set of size $M/2$ avoiding $v$. If an exceptional label is an endpoint, orient to put it at the upper endpoint, and otherwise use either orientation. Choose an even $L$ with $N/5\le L\le N/4$ such that neither $a+L-1$ nor $a+L$ is exceptional. There are many such choices for large $N$. Put $J=[a,a+L-1]$, so its endpoints are not exceptional, and reserve the suffix $J'=[a+L,C]$.

If $M$ is even, select a core independent set $I$ of size $M/2$; choose it avoiding $v$ when the upper exterior label is odd exceptional. If $M$ is odd and $a$ even, choose an independent set of size $(M+1)/2$ and mark one of its vertices $u$. If $M$ is odd and $a$ odd, choose an independent set of size $(M-1)/2$ avoiding $v$ and mark $u=v$. This last choice is possible by the assumed lower bound on $\alpha(H)$. Give the vertices in $I$ even labels and the others odd labels. Pair the vertices arbitrarily across the two parities, leaving just $u$ unpaired when $M$ is odd. In this latter case pair $u$ formally with one auxiliary label, not a vertex of $H$, of the opposite parity. There are $q=\lceil M/2\rceil$ pairs in all.

Remove these pairs of labels from $J$, using starts $x$ of the parity of $a$, and distribute the starts in the alternating interior slots of a partition into $2q+1$ successive chunks of order $\lfloor L/(2q+1)\rfloor$ (any leftover labels go in the last chunk). Permit starts in chunks numbered $2,4,\ldots,2q$, except their last labels. Each candidate interval has order at least $N/(20(M+1))$ for sufficiently large $N$, and all intervening blocks left after the omissions have even order at least $k$. Their endpoints can be kept nonexceptional by excluding the at most two starts for which $x-1=z$ or $x+2=z$. For the joining jump to the suffix choose two distinct odd primes $p_1,p_2$ in
\[
 [L+2k,N-L-2k].
\]
Such primes exist by the explicit relative prime interval Lemma~\ref{lem:explicit-small-relative-prime} (two applications), since the lower bound is a positive fraction of $N$, and the upper bound is at least $3N/4-2k$. Both exceed $L$ and $\sqrt N$ for large $N$. If $M$ is odd, additionally exclude the start of the auxiliary pair for which its auxiliary label $x+1$ would be divisible by both primes; there is at most one, since the product exceeds $N-1$.

Choose the starts by Lemma~\ref{lem:puncture-pair-selection} without fixed labels. Assign each pair to its prescribed vertices by parity (when $M$ is odd the marked vertex $u$ gets $x$ of parity $a$, the auxiliary label is $x+1$). The labels assigned to the core give a coprime labeling of its edges. Indeed, even vertices are independent; at the prime three only even members can be divisible; at five the removed labels avoid divisibility; at primes seven through $Y$ they also avoid divisibility. At larger primes, different pairs do not share a prime, and within a pair the two labels are consecutive. This proves the required coprimality. Notice also that if $M$ is odd, the label $x-1$ just before the auxiliary pair is coprime to the specified root label when their parities allow an edge: it is indivisible by three, is permitted to be divisible by five but all core labels avoid five, and has no conflict at larger odd primes with a different pair. If the root is the marked vertex itself, the edge is consecutive.

Every remaining even block in $J$ has a special Hamiltonian cycle by Theorem~\ref{thm:special-even-cycle}, since its endpoints are nonexceptional and its order is at least $k$. The pair starts satisfy $x\not\equiv1\pmod3$ and $x\not\equiv2\pmod5$: the former follows from the even member being a multiple of three, and the latter from the fixed residue at five. Join the cycles across all omitted pairs by Lemma~\ref{lem:punctured-cycle-join}. This yields a Hamiltonian cycle of the complement of the omitted labels in $J$.

For $M$ even, open this cycle at a label adjacent numerically to the root label. Such a label exists on its side of its omitted pair, because the intervening blocks have order at least $k$. The root is joined by a consecutive edge. The cycle has even order and alternates, so its opened path finishes with a label of the same parity as the root label. The two terminal choices differ by less than $L<p_1$, so at least one is coprime to $p_1$. Use that terminal $w$ and jump to $w+p_1$ in the suffix. The landing has central margins at least $2k$.

For $M$ odd, write $x,x+1$ for the auxiliary pair. Open the merged cycle by deleting the cross edge $\{x-1,x+2\}$ and traverse it from $x-1$ to $x+2$, then append the auxiliary label $x+1$ by a consecutive edge. The root is coprime to the first label $x-1$: if $a$ is even the first label is odd and the root has either parity; if $a$ is odd the root is the marked odd vertex and the first label is even. The odd-prime verification was given above. The terminal auxiliary label is coprime to one of $p_1,p_2$ by the exclusion. Jump from it positively by that prime into the suffix, again centrally.

We check all suffix possibilities. If $M$ is even, $N$ is even and $J'$ is even. When neither endpoint is exceptional it is Hamiltonian, permitting any landing. If its upper endpoint is even exceptional, Theorem~\ref{thm:central-even-path} permits either central landing parity. If that endpoint is odd exceptional, we chose the root odd, so the jump lands even and the same theorem applies. The lower endpoint is not exceptional by the choice of $L$. If $M$ is odd, $N$ and the suffix are odd. For even $a$, the auxiliary terminal is odd, and the landing even; the suffix starts even and admits a path from that central even label by Theorem~\ref{thm:central-even-path}. For odd $a$ the suffix starts odd and is Hamiltonian, so any landing works. This concatenation uses all labels outside the core exactly once on the attached path, of length $s$. All its edges, and the attachment edge, are coprime.

\emph{Exceptional odd exterior with a forced even root.}
Now $M$ is even, $z$ is an odd exterior label, and every independent set of size $M/2$ contains the root. Orient to put $z=a$. Choose $I,w$ as in the second alternative of~\eqref{eq:eventual-even-criterion}, so $v\in I$ and $w\notin I$ has at most one neighbor in $I$. Give $w$ the label $z$. Write $d$ for its number of neighbors outside $I$, and assign to these neighbors the odd labels
\[
 z+b_j,\qquad b_j=2^{4j-1},\quad 1\le j\le d .
\]
Reserve the pair $z,z+1$ and each pair $z+b_j,z+b_j+1$. If $w$ has a neighbor in $I$, give it the even label $z+1$; otherwise assign that label to any vertex in $I$. Assign the other even partners of the reserved pairs to any distinct remaining vertices in $I$. This is possible because $d+1\le M/2$. All neighbors of $w$ have now been labeled. The labels of its edges are coprime, by the consecutive or dyadic differences from the odd integer $z$.

All other edges between vertices of these reserved pairs are coprime. Even vertices in $I$ are independent, and each other reserved odd label has a positive power of two as offset from $z$. Every odd prime dividing a difference between these reserved labels is less than $k$ if $N$ is large enough, and divides $z$ but does not divide the power-of-two offset. Prime two cannot divide both labels on an edge. Take $B=2^{4d+2}$, larger than the reserved positive offsets (with $B=4$ if $d=0$). Apart from $z$ itself the fixed labels satisfy the hypothesis of Lemma~\ref{lem:puncture-pair-selection}. The remaining core vertices are balanced in parity. Pair them, with starts odd as $a$ is odd, chosen in alternating interior slots of the long even interval beyond the last reserved pair. This interval has order at least $N/2$ for large $N$, so the same lower bounds on candidate lengths and intervening even blocks hold. Use the lemma with the positive-offset fixed labels. All ordinary pair labels avoid odd primes five through $Y$; their possible common factor three with any reserved even label is immaterial because even vertices are independent. Reserved odd labels other than $z$ are prime to three, and all neighbors of $w$, carrying $z$, were already assigned. At primes greater than $Y$ the lemma excludes every conflict with the positive-offset reserved labels and between different ordinary pairs. Consequently every core edge is coprime.

There are even intervals of unused labels between the initial reserved pairs. If $d\ge1$ the first is $[z+2,z+7]$, of order six, and both offsets $2,7$ are not divisible by $Q_6=15$, which divides $z$. Subsequent such intervals have endpoints $z+b_j+2,z+16b_j-1$ and order $n=15b_j-2\ge118$. Here $Q_n>2n^2>16b_j-1$ by~\eqref{eq:tadpole-primorial}; also $Q_n\mid z$ since $k>B$. Both endpoints are thus nonmultiples of $Q_n$. These short blocks have the special boundary-edge cycles. All long blocks after the last reserved pair have order at least $k$ and endpoints different from $z$, hence also have the special cycles. When $d=0$ there are only these long blocks. In particular the full complement of the core consists of even blocks with distinct boundary edges. Join them across every internal omitted pair. The exceptional reserved starts $z+b_j$ satisfy the same two residue conditions for the join: they are two modulo three and three modulo five, because $4j-1\equiv3\pmod4$. Ordinary omitted starts satisfy the conditions by construction. No join across the initial pair $z,z+1$ is needed. Thus the unused labels have a coprime Hamiltonian cycle. The root belongs to $I$, and its even label is the second member of some omitted pair. The following consecutive label is unused, by the spacing of the pairs. Open the complement cycle at that label and join it to the root. This gives the required even path in the exceptional case.

The two constructions exhaust the full intervals. Their thresholds are uniform over translations. When the maximum degree of $H$ is at most $\Delta$, the parameter $B$ in the exceptional construction is bounded by $2^{4\Delta+2}$. In general it is at most $2^{4M+2}$. The pair-selection lemma gives the stated uniform bounds for $N$ and hence for sufficiently large $s$ (enlarging the constants to absorb the remaining elementary size conditions). Undo the orientation. This proves sufficiency and the theorem.
\end{proof}

The extra condition for even cores is genuine. For example, take $H$ to be the join of a clique on $j\ge2$ vertices and an independent set on $j$ vertices, and choose $v$ in the independent part. That part is the unique independent set of size $j$: any independent set meeting the clique has size one. Every exterior vertex has $j$ neighbors in this set. Hence $\alpha(H_v(s))=|V(H_v(s))|/2$ for even $s$, but none of these graphs is uniformly prime, by Theorem~\ref{thm:eventual-even-attachment}. The odd exterior obstruction is not simply the usual independence inequality.

\begin{corollary}[One long path on a sparse core]\label{cor:sparse-one-long}
Let $H$ be any graph with $|E(H)|\le |V(H)|=M$, and let $v$ be any specified vertex. For every sufficiently large $s$, of either parity, $H_v(s)$ is uniformly prime if and only if
\[
 \alpha(H_v(s))\ge\lceil(M+s)/2\rceil .
\]
For even $s$ the threshold of Theorem~\ref{thm:eventual-even-attachment} suffices, and for odd $s$ its threshold for the order-$M+1$ core plus one suffices.
\end{corollary}
\begin{proof}
For even $s$, only the even-order extra condition needs verification. If an independent set $I$ of size $M/2$ cannot avoid $v$, suppose every vertex outside $I$ has at least two neighbors in $I$. Counting cross edges gives at least $M$ edges, so the assumption on $|E(H)|$ forces all edges to be cross edges. Then the complement of $I$ is independent of size $M/2$ and avoids $v$, a contradiction. Hence the second alternative of~\eqref{eq:eventual-even-criterion} holds. For odd $s$ first adjoin one leaf at $v$ to obtain a graph of order $M+1$ with at most $M+1$ edges, and then lengthen the leaf by $s-1$ even edges. Independence-admissibility of this intermediate graph is equivalent to that of the target by Proposition~\ref{prop:selected-arms-independence}. Apply the even case at its new leaf. Necessity is universal.
\end{proof}

\begin{theorem}[Exact eventual selected-root extension criterion]\label{thm:eventual-selected-attachments}
Fix any nonempty graph $H$, a positive integer $q$, and specified attachment vertices $v_1,\ldots,v_q$ (repetitions are allowed). Prescribe the parity of each pendant-path length. Form the fixed graph $K$ by adjoining at each $v_i$ a path of length one if its prescribed length is odd and two if it is even; denote the resulting distinct leaves by $u_i$ and put $M=|V(K)|$. For arbitrary sufficiently large lengths of the prescribed parities, independently of their ratios, the resulting graph is uniformly prime if and only if:
\begin{enumerate}
\item $\alpha(K)\ge\lceil M/2\rceil$;
\item if $M$ is even, either some independent set of size $M/2$ omits at least one of the $u_i$, or some independent set $I$ of size $M/2$ has a vertex $w\notin I$ with $|N_K(w)\cap I|\le1$.
\end{enumerate}
These conditions are necessary for all positive lengths of the indicated parities. If $|E(H)|\le |V(H)|$, condition 2 is automatic whenever condition 1 holds. In this sparse case the criterion is precisely
\[
 \alpha(H-O)\ge\left\lceil\frac{|V(H)|-o}{2}\right\rceil ,
\]
where $O$ is the set of roots of odd attachments and $o$ their number, counted with multiplicity.
\end{theorem}
\begin{proof}
The target differs from $K$ by even increments at the $q$ distinct leaves. The independence obstruction is therefore equivalent to condition 1, by Proposition~\ref{prop:selected-arms-independence}. If $M$ is even and the first alternative of condition 2 fails, then $\alpha(K)=M/2$ and each set of that size contains all the $u_i$. Use the full interval starting at the odd primorial $Q_N$, where $N$ is the target order. Every even extension contributes at most half its new vertices to the even-label independent set, so the core contributes exactly $M/2$ and all specified leaves have even labels. Each positive even increment must alternate, beginning odd and ending even. Its odd-labeled vertices have two even neighbors, and cannot carry the exterior odd label $Q_N$. If an increment is zero it contributes no vertices. The exterior label must therefore occur on a core vertex having at most one even neighbor in the core, proving condition 2.

For sufficiency choose $u_i$ omitted by a half-size independent set if that alternative is available, and otherwise choose any $u_i$. For odd $M$ choose any. Theorem~\ref{thm:eventual-even-attachment} gives a uniformly prime seed by lengthening the path at this leaf by a fixed sufficiently large even number $b$, leaving everything else unchanged. From its new leaf and the other $q-1$ original stub leaves the remaining desired extensions are all even, at distinct roots. Theorem~\ref{thm:multi-path-all-lengths} now gives uniform primality when every desired length is sufficiently large to accommodate its seed and the required extension. These thresholds depend only on the fixed graph, roots and parity pattern, not on the ratios.

If $|E(H)|\le|V(H)|$, the same holds for $K$, so the counting argument of Corollary~\ref{cor:sparse-one-long} gives condition 2. Proposition~\ref{prop:selected-arms-independence} evaluated on $H$ expresses condition 1 as the displayed inequality. This proves the result.
\end{proof}

This covers arbitrary fixed cactus cores as well, with the explicit second condition when needed, instead of assuming that the fixed core has a contiguous periodic labeling. In particular, both the number and positions of the selected roots can be arbitrary for a fixed core.

\subsection{Short arms on every fixed three-leaf skeleton}

Choose a monotone function $F_5(M)=\lceil\exp(C_5(M+1)^4)\rceil$, with the constant sufficiently large for the degree-five bound in Theorem~\ref{thm:eventual-even-attachment}. We record two consequences for the arbitrary short-arm problem without any finite certificate hypothesis.

\begin{corollary}[One long terminal arm of arbitrary parity]\label{cor:three-leaf-one-long}
Let $G$ be a connected three-leaf unicyclic graph, with skeleton of order $D$ and terminal lengths $r,s,t$. If
\[
 t\ge F_5(D+r+s+2)+2,
\]
then $G$ is uniformly prime if and only if $\alpha(G)\ge\lceil |V(G)|/2\rceil$.
\end{corollary}
\begin{proof}
Shorten the $t$-arm to its positive parity-matched length $t_0\in\{1,2\}$. The resulting graph has order at most $D+r+s+2$, is still unicyclic with three leaves, and is independence-admissible exactly when the target is, by Proposition~\ref{prop:three-leaf-skeleton}. Its maximum degree is at most five: the degree sum identity for a connected unicyclic graph with three leaves gives $\sum_{\deg(v)\ge3}(\deg(v)-2)=3$. Its edge count equals its order. Apply the even case of Corollary~\ref{cor:sparse-one-long} at the shortened leaf to lengthen it by $t-t_0$. No restriction on the fixed lengths $r,s$ or the skeleton is needed. Necessity is universal.
\end{proof}

\begin{corollary}[Two long terminal arms of arbitrary parities]\label{cor:three-leaf-two-long-all-parity}
For the same graphs put
\[
 X=D+r+4,\qquad b=2\lceil F_5(X)/2\rceil,\qquad
 T(X)=b+2+\max\{3300,16(X+b)\}.
\]
If $\min(s,t)\ge T(X)$, then $G$ is uniformly prime if and only if it is independence-admissible. In particular both long arms may be odd, with any fixed positive third arm and arbitrary fixed skeleton.
\end{corollary}
\begin{proof}
Shorten each of $s,t$ to its positive parity-matched length in $\{1,2\}$; the resulting core has order at most $X$ and satisfies the independence condition whenever $G$ does. Adjoin the even increment $b$ at the shortened $s$-leaf, using Corollary~\ref{cor:sparse-one-long}; this gives a uniformly prime seed of order at most $X+b$. Now the two increments remaining are even, at distinct leaves, each at least $\max(3300,16(X+b))$. Corollary~\ref{cor:explicit-two-arm} extends them independently, and recovers $G$. Necessity follows as before.
\end{proof}

\begin{theorem}[Finite reduction for every three-leaf terminal skeleton]\label{thm:three-leaf-fixed-skeleton-finite}
For each fixed order $D$ of a terminal skeleton there are finite bounds on the three terminal-arm lengths of any counterexample to the three-leaf independence criterion with that skeleton order. More precisely, arrange $r\le s\le t$, put
\[
\begin{gathered}
 A=\max\{10^{10}+50000D,77000000D\},\\
 B_0=\max\{A,T(D+A+4)\},\qquad C_0=F_5(D+A+B_0+2)+2,
\end{gathered}
\]
with $T$ as in Corollary~\ref{cor:three-leaf-two-long-all-parity}. Every independence-admissible non-uniformly-prime graph of that skeleton order has
\[
 r<A,\qquad s<B_0,\qquad t<C_0 .
\]
\end{theorem}
\begin{proof}
If $r\ge A$, Corollary~\ref{cor:three-leaf-smaller-cutoff} applies. Otherwise $r<A$, and if $s\ge B_0$, Corollary~\ref{cor:three-leaf-two-long-all-parity} applies by monotonicity of the threshold. In the remaining case $r<A$, $s<B_0$, if $t\ge C_0$, Corollary~\ref{cor:three-leaf-one-long} applies. This exhausts the range outside the displayed box of lengths. For fixed $D$ the skeleton and its attachment positions have only finitely many possible profiles by Proposition~\ref{prop:three-leaf-skeleton}, so the reduction is to a finite family of graphs. Each such graph can in principle be decided over a finite primorial period of starts. These sufficient bounds are not intended as practical enumeration limits.
\end{proof}

The independence criterion is thus reduced to finitely many arm choices at each fixed skeleton order, not merely when the short arms fit in a bounded certificate catalogue. The global order reduction is established in Corollary~\ref{cor:three-leaf-global-finite}.

\section{Simultaneous subdivisions and bounded-complexity criteria}\label{nav:sec:bounded-complexity-cacti}

The two-ended version of the distributed-core construction resolves the growing-skeleton regime. In a fixed graph reserve sufficiently long degree-two chains at the places where subdivisions are desired. The edge within a reserved chain that is to be replaced may be chosen after assigning labels, since every such choice produces the same graph up to isomorphism. The key numerical layout keeps the core in a block of the smallest length scale, puts the other long blocks in increasing order, and splits the largest one around them. Prime windows then depend on their own block sizes rather than on the largest size.

\begin{lemma}[Independence under even subdivision]\label{lem:even-subdivision-alpha}
Let $S$ be a graph with an edge $uv$, and replace this edge by a path with $2j$ new internal vertices, $j\ge1$. The resulting graph $G$ satisfies
\[
 \alpha(G)=\alpha(S)+j .
\]
Thus independence-admissibility is unchanged by any number of even subdivisions.
\end{lemma}
\begin{proof}
Fix the selected vertices among the original vertices, forming an independent set $I$ of $S-uv$. The maximum number of new vertices that can be added is $j$ when at most one of $u,v$ is selected, and $j-1$ when both are selected: in the latter case both outer vertices of the internal path are forbidden, leaving a path of order $2j-2$. If both are selected, deleting one gives an independent set of $S$ of size $|I|-1$; otherwise $I$ itself is independent in $S$. Hence the total is at most $\alpha(S)+j$, and any maximum independent set of $S$ attains that bound. Iteration proves the last assertion.
\end{proof}

\begin{lemma}[Joining cycles across three omitted labels]\label{lem:triple-hole-join}
Suppose the neighboring even blocks on either side of $x,x+1,x+2$ have special Hamiltonian cycles containing the boundary edges $\{x-2,x-1\}$ and $\{x+3,x+4\}$. If $x\not\equiv1,2\pmod5$, the cycles can be joined across the triple omission while preserving their other exterior boundary edges.
\end{lemma}
\begin{proof}
Delete the indicated edges and insert $\{x-2,x+3\}$ and $\{x-1,x+4\}$. Each has difference five, and each is coprime by the residue hypothesis. Together with the two opened cycles they form a single cycle on all retained labels. As for Lemma~\ref{lem:punctured-cycle-join}, subsequent joins at other boundary edges preserve these new edges.
\end{proof}

\begin{lemma}[Arithmetic packets at the smallest scale]\label{lem:subdivision-packets}
Fix $M,q,B\ge1$. Inside an interval of order at most $h$ prescribe at most $M$ separated candidate intervals of order at least $h/(100(M+1))$, such that the five-label packets
\[
 [x-1,x+3]
\]
for choices in different candidate intervals are disjoint and lie in the containing interval. For each start prescribe whether it is a pair omission (two labels) or a triple omission (three labels), and its parity $p\in\{0,1\}$. Exclude at most $30q+10$ starts per interval. Set $k=2\lfloor h/(10000(M+q+1))\rfloor$.

For sufficiently large $h$ the starts can be selected to satisfy the following conditions. For a pair use
\[
 x\equiv\begin{cases}0\pmod6,&p=0,\\5\pmod6,&p=1,\end{cases}
 \qquad x\equiv1\pmod5 .
\]
For a triple use the same modulo-six residue, and use $x\equiv0\pmod5$ if $p=0$, $x\equiv4\pmod5$ if $p=1$. Every packet avoids divisibility by primes $7\le p'\le Y$, where $Y\ge\max(7,B)$ is chosen in terms of the fixed parameters. No prime greater than $Y$ divides labels in two different packets. Moreover, if $z$ lies in the containing interval with $Q_k\mid z$ and there are at most $M$ fixed labels $z+d$ for $1\le d\le B$ in that interval and outside all packets, no prime greater than $Y$ divides both such a fixed label and a packet label.

For fixed $q,B$ a threshold of the form $\exp(C_{q,B}(M+1)^4)$ suffices.
\end{lemma}
\begin{proof}
The density for any of the four local prescriptions is
\[
 \delta=\frac1{30}\prod_{7\le p'\le Y}(1-5/p')
 \asymp(\log Y)^{-5}.
\]
The Chinese remainder theorem and Mertens' estimate give this exactly as in Lemma~\ref{lem:puncture-pair-selection}, with the convergent product of ratios $(1-5/p')/(1-1/p')^5$. In particular all densities are positive, since the first prime of the product is seven. With $P=\prod_{p'\le Y}p'$, complete periods supply at least $\delta D_i/4$ permitted starts in each candidate interval of order $D_i\ge D=h/(100(M+1))$ once $D$ is sufficiently large compared with $P$ and the finite exclusions.

Independently sample permitted starts. The probability that a packet contains a multiple of a prime $p'>Y$ is at most $20\delta^{-1}(1/p'+1/D)$. Distinct labels in the containing interval can have no common prime divisor greater than $h-1$. The sum of conflict probabilities over pairs of packets and primes is bounded by
\[
 \frac{400 M^2}{\delta^2}
 \left(\frac1{Y-1}+\frac{2(1+\log h)}D+\frac h{D^2}\right).
\]
First choose $Y$ to make the reciprocal-square contribution less than $1/4$. For the fixed positive-offset labels, when $Y<p'<k$ the prime divides $z$ but not $d$, hence does not divide that label. For $p'\ge k$ use the prime-counting upper bound as in Lemma~\ref{lem:puncture-pair-selection}. The total is
\[
 O\left(\frac{M^2}{\delta}\pi(h)\left(\frac1k+\frac1D\right)\right)
 =O\left(\frac{M^2(M+q+1)}{\delta\log h}\right).
\]
All residual probabilities tend to zero for fixed parameters. Their sum is less than one once $h$ is large enough.

For fixed $q,B$ take $Y=c_B(M+1)^4$ rounded upwards, increasing $c_B$ so the first bound is less than $1/4$ for every $M$, and so $Y\ge B,7$. This is possible since $(\log Y)^{10}/Y$ decays faster than $M^{-2}$ on this choice with sufficiently large $c_B$. Use $\log P=O(Y)$ and $(M+1)^3(\log(M+2))^5=O((M+1)^4)$ in the other estimates. Enlarging $C_{q,B}$ for the finite-size bounds and exclusions proves the asserted exponential threshold. The argument depends only on the containing interval length, not its translation or the length of any larger interval in which it lies.
\end{proof}

A reserved chain throughout this section is a path of degree-two internal vertices, with prescribed ends which may coincide if the chain is a cycle returning to its initial vertex. All internal vertices are distinct; different chains have disjoint internal vertices and no internal vertex is an end of another chain. Lengthening a chain by replacing any one of its internal edges by a longer path is independent, up to graph isomorphism, of the chosen internal edge. We use only chains of length at least three, so returning chains and multiple chains between common ends cause no ambiguity for the underlying simple graph.

\begin{theorem}[Simultaneous long even subdivisions of a sparse core]\label{thm:simultaneous-even-subdivisions}
Let $S$ be a simple graph of order $M$, maximum degree at most $\Delta$, with $|E(S)|\le M$ and with at least one leaf. Fix $q\ge1$ reserved chains as above, each of length at least $4\Delta+7$ edges. Independently lengthen chain $i$ by an even number $t_i$ of new vertices, and let $G$ be the resulting graph. For sufficiently large $\min_i t_i$, without any restriction on the ratios of the $t_i$,
\[
 G\text{ is uniformly prime}
 \quad\Longleftrightarrow\quad
 \alpha(S)\ge\lceil M/2\rceil
 \quad\Longleftrightarrow\quad
 \alpha(G)\ge\lceil |V(G)|/2\rceil .
\]
For fixed $q,\Delta$ the sufficient threshold for the minimum can be bounded by $C_{q,\Delta}(M+2)\log(M+2)$.
\end{theorem}
\begin{proof}
We deduce this special case from Theorem~\ref{thm:general-simultaneous-subdivisions} below, whose proof is independent of the sparse case. Lemma~\ref{lem:even-subdivision-alpha} gives the second equivalence. Uniform primality implies the independence inequality. Conversely, assume the latter for $S$. To apply the general theorem it remains only to verify condition~2 of $\mathcal A(S)$, defined below, when $M$ is even.

Take an independent set $I$ of size $M/2$. If every vertex outside $I$ has at least two neighbors in $I$, there are at least $M$ crossing edges. Since $|E(S)|\le M$, every edge crosses, and each vertex outside $I$ has degree two. A leaf therefore belongs to $I$. Replacing $I$ by its independent complement makes that leaf an outside vertex with just one neighbor in the new set. This proves the required condition in all cases.
\end{proof}

\subsection{Global finite reduction for bounded-leaf trees and unicyclic graphs}

\begin{theorem}[Bounded-leaf global eventual classification]\label{thm:bounded-leaf-global}
For every fixed positive integer $\lambda$ there exists $N_\lambda$ such that every connected tree or connected unicyclic graph $G$ with at least one and at most $\lambda$ leaves and order $N\ge N_\lambda$ is uniformly prime if and only if
\[
 \alpha(G)\ge\lceil N/2\rceil.
\]
In particular, all sufficiently large trees with a fixed bound on their number of leaves are uniformly prime.
\end{theorem}
\begin{proof}
Necessity is universal. Suppress the degree-two vertices, retaining the leaves and the vertices of degree at least three, and record the positive edge lengths of the resulting chains. A returning cycle becomes a loop in this description, and two distinct chains between the same vertices give parallel edges; the underlying expanded graph is simple. For a tree with $\ell$ leaves, the degree identity gives $\sum_{\deg(v)\ge3}(\deg(v)-2)=\ell-2$; for a unicyclic graph with $\ell$ leaves it gives $\ell$. Thus there are at most $\lambda$ branch vertices, at most $2\lambda$ retained vertices, at most $2\lambda$ chains (edges of the suppressed tree or unicyclic multigraph), and maximum degree at most $\lambda+2$. In particular only finitely many suppressed profiles are possible. A cycle without leaves is excluded by the hypothesis, so every graph here has such a chain decomposition.

Suppose there were an infinite sequence of independence-admissible non-uniformly-prime graphs of unbounded order in this class. Pass to a subsequence with one fixed suppressed profile and fixed parities of all chain lengths. By successive subsequence selection, each chain length is either a fixed constant or tends to infinity. At least one tends to infinity, since the orders are unbounded. Retain all the fixed chain lengths. For each diverging chain, shorten it to either $R=4(\lambda+2)+7$ or $R+1$ according to its parity. The resulting fixed graph $S$ is simple, has the original leaves and cyclomatic number, and is independence-admissible by Lemma~\ref{lem:even-subdivision-alpha}. (The chains shortened from diverging lengths remain longer than two, so even if their ends coincide or are shared with another chain, no loop or parallel edge of the underlying simple graph is created.) The diverging chains in $S$ satisfy the reserved-chain hypotheses of Theorem~\ref{thm:simultaneous-even-subdivisions}. Their even increments tend independently to infinity. That theorem proves uniform primality for all sufficiently far members of the subsequence, a contradiction.

For trees, the larger bipartition class has size at least $\lceil N/2\rceil$, proving the stated unconditional eventual result. This establishes existence of $N_\lambda$.
\end{proof}

\begin{corollary}[A finite absolute range for the three-leaf criterion]\label{cor:three-leaf-global-finite}
There is a finite absolute order bound beyond which every connected unicyclic graph with exactly three leaves is uniformly prime precisely when its independence number is at least half its order rounded upwards. In particular, the entire three-leaf independence criterion reduces to finitely many graphs, with no bound on the skeleton order assumed in advance.
\end{corollary}
\begin{proof}
Apply Theorem~\ref{thm:bounded-leaf-global} with $\lambda=3$. This addresses the previously unbounded skeleton cases as well as the bounded skeleton family of Theorem~\ref{thm:three-leaf-fixed-skeleton-finite}.
\end{proof}

\begin{corollary}[A recursive form of the absolute bound]\label{cor:bounded-leaf-recursive-cutoff}
In Theorem~\ref{thm:bounded-leaf-global} put $b=2\lambda$, $R=4(\lambda+2)+7$, and choose a constant $C_\lambda$ sufficiently large that
$A(m)=\lceil C_{\lambda}(m+2)\log(m+2)\rceil$
dominates the thresholds of Theorem~\ref{thm:simultaneous-even-subdivisions} for $q\le b$ and $\Delta\le\lambda+2$. Define the integers
\[
 D_0=R+2,\qquad
 D_{j+1}=D_j+R+2+A(1+bD_j)\quad(0\le j<b).
\]
Then every independence-admissible counterexample in the stated class has order at most $1+bD_b$.
\end{corollary}
\begin{proof}
If any chain length exceeds $D_b$, the other lengths, numbering at most $b-1$, cannot occupy all $b$ disjoint intervals $(D_j,D_{j+1}]$. Choose an empty interval. Retain each length at most $D_j$ and shorten every length greater than $D_{j+1}$ to $R$ or $R+1$ of its parity. The resulting graph $S$ has order at most $1+bD_j$, since a tree has order one plus the sum of the chain lengths and a unicyclic graph has order their sum, and $R+1\le D_j$. Each lengthened chain now has even increment greater than $A(1+bD_j)$. Uniform primality follows from Theorem~\ref{thm:simultaneous-even-subdivisions}, a contradiction. If all chain lengths are at most $D_b$, the order is at most $1+bD_b$. This proves the bound. The recurrence uses a fixed number of iterations of a function of order $m\log m$ for fixed $\lambda$. The constants are not optimized.
\end{proof}

\subsection{The exterior condition for arbitrary cores}

The sparseness assumption in Theorem~\ref{thm:simultaneous-even-subdivisions} can be replaced by an exact combinatorial condition. It is helpful to express it without reference to numerical labels.

For a nonempty graph $G$ of order $n$, write $\mathcal A(G)$ for the following two requirements:
\begin{enumerate}
\item $\alpha(G)\ge\lceil n/2\rceil$;
\item if $n$ is even, some independent set $I$ of size $n/2$ has a vertex $w\notin I$ with $|N_G(w)\cap I|\le1$.
\end{enumerate}
The second condition is automatic if $n$ is even and $\alpha(G)>n/2$: take $w$ in a larger independent set and choose $I$ of size $n/2$ from its other vertices.

\begin{lemma}[The odd-exterior obstruction and independent-set exchange]\label{lem:odd-exterior-general}
Uniform primality of a nonempty graph implies $\mathcal A(G)$. A connected uniformly prime graph of order at least two also has a leaf. For a graph of even order with $\alpha(G)=n/2$, condition 2 of $\mathcal A(G)$ is equivalent to the existence of two maximum independent sets differing by exactly one exchanged vertex.
\end{lemma}
\begin{proof}
The independence obstruction has already been established. In the interval starting at the odd primorial $Q_n$, when $n$ is even, the even-labeled vertices form an independent set of size $n/2$. The odd exterior integer $Q_n$ is coprime to exactly one even label in the interval, $Q_n+1$, because every larger odd difference less than $n$ has an odd prime factor dividing $Q_n$. Its vertex therefore supplies condition 2. For the even exterior integer $2Q_n$ in the interval beginning there, no other even integer is coprime to it, and the only coprime odd label in that interval is $2Q_n+1$ by the same odd-difference argument. Its vertex has degree at most one. In a connected graph on at least two vertices it is a leaf.

Finally, in a maximum independent set $I$ any vertex outside has at least one neighbor in $I$. If it has exactly one, removing that neighbor and inserting the outside vertex gives another maximum independent set. Conversely, if $I'=(I-\{x\})\cup\{w\}$ is a maximum independent set with $w\notin I$, the only possible neighbor of $w$ in $I$ is $x$. This proves the equivalence.
\end{proof}

The negation of condition 2 at $\alpha(G)=n/2$ is that every maximum independent set is $2$-dominating: every vertex outside the set has at least two neighbors in it. Chellali~\cite{Chellali2006Cactus} studied bounds on the minimum size of $2$-dominating sets in cactus graphs. Here it is instead the exchangeability of maximum independent sets that controls the odd-exterior label.

\begin{lemma}[Preservation of the exterior condition along chains]\label{lem:chain-exterior-invariance}
Let $S$ contain internally disjoint reserved degree-two chains, as defined above, of lengths at least four. Let $G$ be obtained by lengthening any of these chains by even numbers of internal vertices. Then
\[
 \mathcal A(S)\quad\Longleftrightarrow\quad\mathcal A(G).
\]
\end{lemma}
\begin{proof}
Independence-admissibility and the excess above half the order are preserved by Lemma~\ref{lem:even-subdivision-alpha}. Orders have the same parity. If the independence inequality fails, both conditions are false. If the orders are odd, or if the excess above half is positive, there is nothing further to prove. Assume both orders are even and both independence numbers equal half their orders.

Take a maximum independent set in either graph. On an altered chain of length $l$ edges, write its endpoint membership bits as $e_0,e_1\in\{0,1\}$; if the ends coincide, the same bit is used twice. Because all internal vertices have degree two, the number $m$ of selected internal vertices is maximal under these endpoint constraints, namely
\[
 m=\left\lceil\frac{l-1-e_0-e_1}{2}\right\rceil .
\]
Otherwise we could increase the entire independent set. The chain has no edges with two selected ends. The number of edges with neither end selected is
\[
 l-2m-e_0-e_1\in\{0,1\}.
\]
Indeed each selected internal vertex accounts for two of the other edges and each selected endpoint occurrence for one. The expression is determined by the parity of $l-e_0-e_1$.

Replace this membership pattern on the corresponding chain of the other graph, preserving endpoint bits. If there is no unselected--unselected edge, use the alternating pattern. If there is one, construct the alternating pattern interrupted by just one edge with two unselected ends. Put that edge at the first edge if it was first, at the last edge if it was last, and somewhere in the interior otherwise. The first and last positions remain possible because the endpoint bits and length parity are unchanged. In the interior case, the required parity of the edge position is fixed by the starting bit, and the available interior edge positions include both parities since the new length is at least four. Thus the new pattern exists, has the same endpoint-neighbor membership bits, and is again locally maximal by the displayed count. This also works for a returning chain because the final endpoint bit is the original repeated one.

Carry this out independently on all changed chains. The resulting independent set is maximum by the independence identity, since each internal contribution changes by half the change of length. If an outside vertex with at most one selected neighbor is neither internal to a changed chain nor an endpoint of one, its property is preserved. If it was a retained endpoint, all its incident neighbor-membership bits are unchanged. If it was a degree-two internal vertex of a changed chain, the original chain had an edge with neither end selected. Its counterpart also has one such edge, with at least one internal endpoint. That internal endpoint is outside the new independent set and has at most one selected neighbor. This proves transfer of condition 2 in either direction, hence the equivalence.
\end{proof}

\subsection{Simultaneous subdivisions with a near-linear threshold}

The global separation of Lemma~\ref{lem:subdivision-packets} can be relaxed when the degrees are bounded. Only packets that meet opposite ends of a core edge must avoid a common large prime. For primes larger than the start windows we count divisors of possible differences.

\paragraph{Local packet lemma.}\label{par:subdivision-local-packets}
Fix positive integers $q,\Delta$ and an integer $B\ge1$. Let $M\ge1$, $h\ge2$, and
\[
 g=\left\lfloor\frac{h}{1000(M+q+1)}\right\rfloor.
\]
In an integer interval of order at most $h$ not containing zero, prescribe at most $M$ disjoint intervals of starts of lengths $D_i\ge g$. For every permissible start $x$ require $[x-1,x+3]$ to be contained in the original interval. Require $[x-1,x+3]\cap[y-1,y+3]=\varnothing$ whenever $x,y$ lie in different start intervals. Prescribe a simple graph $F$ on the intervals with maximum degree at most $3\Delta$. For each interval prescribe one of the following pair or triple start residues, where $p$ is the required parity:
\[
\begin{array}{c|cc}
 &p=0&p=1\\\hline
x\pmod6&0&5\\
x\pmod5\text{ (pair)}&1&1\\
x\pmod5\text{ (triple)}&0&4
\end{array}
\]
Exclude at most $30q+10$ possible starts per interval.
There exist $Y\ge\max\{7,B\}$ depending only on $\Delta,B$, and a constant $C_{q,\Delta,B}$, such that whenever
\[
 h\ge C_{q,\Delta,B}(M+2)\log(M+2),
\]
one can select starts satisfying the local prescriptions and exclusions so that every packet avoids divisibility by primes from $7$ through $Y$, and no prime greater than $Y$ divides labels in two packets whose intervals are adjacent in $F$.

\begin{proof}
Choose $Y$ sufficiently large as specified below, independently of $M$ and $h$. Restrict each interval to $g$ consecutive positions, so that $D_i=g$ throughout the proof. For the prescribed residue class modulo 30, the five labels in a packet exclude five distinct residues modulo every prime $7\le p'\le Y$. By the Chinese remainder theorem the proportion of permitted starts in a full period of length $P=\prod_{p'\le Y}p'$ is
\[
 \delta=\frac1{30}\prod_{7\le p'\le Y}(1-5/p').
\]
Mertens' theorem gives $\delta\asymp(\log Y)^{-5}$: the quotient by the fifth power of the corresponding Mertens product converges to a positive limit. Since $P$ and $\delta$ are fixed once $Y$ is chosen, for $g$ sufficiently large in terms of $q,Y$ each interval contains at least $\delta D_i/4$ permitted starts even after its prescribed exclusions. Indeed, complete periods account for at least $D_i-P$ positions. All these estimates are uniform in the translation of the interval.

Choose one start independently and uniformly from each permitted set. For an edge $ij$ of $F$ let $A_{ij}$ be the event that a prime greater than $Y$ divides a label in each of the two packets. Take $g>Y$. For $Y<p\le g$ at most $5(g/p+1)\le10g/p$ starts in either window put a multiple of $p$ in its packet. By independence the contribution of these primes to $\Pr(A_{ij})$ is at most $1600\delta^{-2}/Y$.

For $p>g$, fix offsets $u,v\in\{-1,0,1,2,3\}$. As the starts $x,y$ vary, the difference
\[
 d=(x+u)-(y+v)
\]
takes at most $2g-1$ values, all nonzero and of absolute value less than $h$. Each has at most $\log h/\log g$ distinct prime divisors exceeding $g$. For each such divisor $p$ and fixed $d$, there is at most one ordered pair of starts: $p\mid x+u$ determines at most one $x$ in its window, and $d$ then determines $y$. Summing over all $25$ offset pairs and dividing by the product of the two permitted set sizes gives
\[
 \Pr(A_{ij})\le \delta^{-2}
 \left(\frac{1600}{Y}+\frac{800\log h}{g\log g}\right).
\]
This estimate uses the length of the containing interval even when its initial label is arbitrarily large.

Put $s=M+q+1$. For $h\ge C s\log(s+1)$ and large $C$, we have $g\ge h/(2000s)$. Since $h/\log h$ is increasing here,
\[
 \frac{h}{s\log h}\ge
 \frac{C\log(s+1)}{\log C+2\log(s+1)} .
\]
The right side tends to infinity uniformly for $s\ge3$ as $C$ increases. Thus $g/\log h$ can be made arbitrarily large. First fix $Y$ so that $1600/(\delta^2Y)<1/(12e\Delta)$, possible by the estimate for $\delta$. Then increase $C$ so the second term is less than $1/(12e\Delta)$ and the complete-period and exclusion estimates hold. For fixed $q$ this requires only the stated order of $h$.

Each event is independent of the collection of events on edges disjoint from its edge. Its dependency degree is at most $6\Delta-2$, so the symmetric Lov\'asz local lemma~\cite{UPGAlonSpencer} applies, since $e(6\Delta-1)/(6e\Delta)<1$. If there are no edges the selection is immediate.
\end{proof}

\paragraph{Arithmetic at the initial label.}
If $Q_k\mid z$ and $0<|m-d|<k$, every common odd prime divisor of $z+d$ and $z+m$ divides $m-d$, hence $Q_k$ and $z$, and therefore both offsets. In particular, if $z+d$ is odd and $d$ is a power of two, including $1$, then $z+d$ and $z+m$ are coprime.

\begin{theorem}[Simultaneous subdivisions of arbitrary admissible cores]\label{thm:general-simultaneous-subdivisions}
Let $S$ be a simple graph of order $M$ with a leaf, maximum degree at most $\Delta$, and $q\ge1$ specified reserved chains each of length at least $4\Delta+7$. Lengthen chain $i$ by a nonnegative integer $t_i$ of vertices, obtaining $G$. There is a constant $C_{q,\Delta}$ such that if
\[
 \min_i t_i\ge C_{q,\Delta}(M+2)\log(M+2),
\]
then $G$ is uniformly prime if and only if $\mathcal A(G)$. If all increments are even, this is equivalent to $\mathcal A(S)$. Necessity of $\mathcal A(G)$ holds for all choices of increments. There is no restriction on the ratios of the $t_i$ or on the number of edges of $S$ beyond the degree bound.
\end{theorem}

\begin{proof}
Necessity follows from Lemma~\ref{lem:odd-exterior-general}. First suppose every increment is even. Then $\mathcal A(S)$ and $\mathcal A(G)$ are equivalent by Lemma~\ref{lem:chain-exterior-invariance}, so assume $\mathcal A(S)$. We treat the other parities at the end.

\emph{Length scales and exterior boundaries.}
Order $t_1\le\cdots\le t_q$, write $h=t_1$, $T=t_q$, and put $N=M+\sum_i t_i$. For a positive integer interval $[a,C]$ of order $N$, use the local parameters
\[
 k_i=2\left\lfloor\frac{t_i}{10000(M+q+1)}\right\rfloor,
 \qquad k_0=2\left\lfloor\frac{h}{10000(M+q+1)}\right\rfloor,\qquad k_*=2\left\lfloor\frac h{200}\right\rfloor.
\]
By increasing $C_{q,\Delta}$ we may ensure $k_*> B=2^{4\Delta+4}$, $k_*\ge k_0\ge12$, and $Q_{k_i}>M+(q+3)t_i$ for every $i$. Indeed $\log Q_k\sim k$ and $k_i$ is bounded below by a positive constant times $t_i/(M+q+1)$; at the stated threshold $t_i/((M+q+1)\log t_i)$ can be made arbitrarily large uniformly in $M,t_i$ by increasing $C_{q,\Delta}$, by the uniform bound for $h/(s\log h)$ in the local packet lemma and monotonicity of $t/\log t$ for $t>e$. In particular $Q_{k_q}>N-1$. If $Q_{k_q}\mid C$, then $Q_{k_q}\nmid a$ since $0<C-a<Q_{k_q}$; replace the full interval by $[-C,-a]$ (negation preserves coprimality), renaming its endpoints $a,C$; after doing so its upper endpoint is not divisible by $Q_{k_q}$. The first endpoint will be handled using the larger scale $Q_{k_*}$.

Choose an even integer $L$ between $h/16$ and $h/8$. The prefix $J$ of length $M+L$ will contain the core labels and the first $L$ new vertices of chain $q$. Next allocate whole blocks of lengths $t_1,\ldots,t_{q-1}$ in that order, and finally the suffix of length $T-L$ for the rest of chain $q$. Split each of these $q$ even blocks into two equal consecutive halves. For $i<q$, each of its two exterior endpoints varies with $L$ by a translation by $L$; for the suffix only its lower endpoint varies, as the upper one is $C$. Exclude the choices of $L$ making these endpoints multiples of their respective $Q_{k_i}$, or making the upper endpoint of $J$ a multiple of $Q_{k_0}$. Each exclusion removes at most one candidate, since the variation is at most $h/16$ and the relevant product exceeds that length. There remain many even choices of $L$. The final upper endpoint was handled by reflection.

For prime jumps into either half of block $i$, we use common windows from any label of
$[a,a+D-1]$, where $D=M+\lfloor h/8\rfloor$ bounds all possible prefix lengths. For a half $[b,c]$ in a given layout the central-jump window, valid for all these source labels, is
\[
 [b-a+2k_i,c-a-D+1-2k_i].
\]
Intersect over all eligible even $L$. The lower endpoint $b$ moves by at most $h/16$ (the midpoint of the suffix moves by only half that amount). Each half has order at least $7t_i/16$, even for the shortened suffix. For $h$ sufficiently large that $D\le h/7$, the common window has width at least
\[
 7t_i/16-h/16-D-4k_i\ge t_i/5 .
\]
Raise its lower endpoint to at least $t_i/40$; its width remains at least $t_i/6$. The upper endpoint is at most $(q+1)t_i$, because preceding whole blocks have lengths no larger than $t_i$. Thus the prime number theorem supplies three distinct odd primes in each trimmed window for sufficiently large $h$ in terms of $q$. For uniformity, cover the normalized range $[1/40,q+1]$ by a fixed mesh of length $1/80$: any window of normalized width at least $1/6$ contains one whole mesh interval of positive length, and the prime number theorem applies to the finitely many resulting intervals of fixed positive multiples of $t_i$. Their pairwise products exceed $D-1$ for large $h$, since each prime is at least $h/40$. Call a label of $[a,a+D-1]$ bad if it is divisible by at least two of the three primes for any of the $2q$ half-windows. There are at most $6q$ bad labels: each of the three pairwise products in a triple can divide at most one integer of this interval. These windows and bad-value exclusions do not require a bound on $T/h$. Fix an eligible $L$.

\emph{Choice of core parities and exceptional initial labels.}
Since the added blocks have even total order, the number of even labels needed among the $M$ core vertices is $M/2$ if $M$ is even; for odd $M$ it is $(M+1)/2$ when $a$ is even and $(M-1)/2$ when $a$ is odd. Choose an independent set $I$ of the required size to receive the even labels.

If $Q_{k_*}\nmid a$, no special initial labels are needed. If $Q_{k_*}\mid a$, put $z=a$ and assign some core vertices to the following initial labels and separated pairs. The assignments will be kept away from every subdivided edge.
\begin{itemize}
\item If $z$ is even, choose $I$ containing a leaf $w$ of $S$. A maximum independent set contains such a specified leaf after replacing its neighbor, if needed, and can be decreased to the required size while keeping $w$. Assign $z$ to $w$ and $z+1$ to its sole neighbor. Reserve this initial pair.
\item If $z$ is odd, choose $I$ and $w\notin I$ with at most one neighbor in $I$. For even $M$ this is precisely condition 2 of $\mathcal A(S)$. For odd $M$, choose $w$ in a maximum independent set and choose $I$ of size $(M-1)/2$ from its other vertices; then it has no neighbor in $I$.

Put $w$ at $z$. If $M$ is even reserve $z,z+1$, and, for each of its $d$ neighbors outside $I$, reserve a pair
\[
 z+b_j,z+b_j+1,\qquad b_j=2^{4j-1}\quad(1\le j\le d),
\]
giving that neighbor the power-of-two offset. Its possible unique neighbor in $I$ gets $z+1$, otherwise an arbitrary member of $I$ gets that label. Assign the even partners of the other pairs to distinct remaining vertices of $I$.

If $M$ is odd, reserve the initial triple $z,z+1,z+2$. Give $z+1$ to the possible unique neighbor in $I$, or any member of $I$ if there is none. Give $z+2$ to one of the odd neighbors of $w$ if any, otherwise to any other outside vertex. Assign the remaining odd neighbors to offsets $b_j=2^{4j+2}$, $j=1,2,\ldots$, reserving pairs $z+b_j-1,z+b_j$ and giving the even partners to distinct remaining vertices of $I$. After this triple and the pairs, the remaining numbers of even and odd core vertices are equal.
\end{itemize}
There are enough even partners: in the even-order odd-exterior case there are $M/2$ vertices outside $I$, including $w$ and its $d$ odd neighbors, and in the odd-order case there is just one extra outside vertex to be accounted for by the initial triple. All edges incident to the exceptional vertex have assigned coprime labels, and all edges between the other reserved vertices are coprime as well. In the odd-exterior case the odd labels other than $z$ have power-of-two offsets. The preceding initial-label observation applies since all reserved offsets are at most $B<k_*$. The even vertices are independent. In the even-exterior case the only assigned edge from $z$ has difference one. All positive reserved offsets are bounded by $B=2^{4\Delta+4}$, and at most $2\Delta+2$ vertices have been assigned, including at most $\Delta+1$ of either parity. Indeed, in the odd-order odd-exterior case, with $d$ neighbors outside $I$, the triple and pairs use $3+2\max\{d-1,0\}$ vertices; the other cases use at most $2+2d$ or just two vertices.

\emph{Choosing the cut edges and ordinary omissions.}
On each reserved chain choose an edge with both ends internal and neither end assigned a special label. At most $2(2\Delta+2)=4\Delta+4$ edges with both ends internal in each chain are forbidden, whereas at least $4\Delta+5$ such edges are available. Different chosen edges have distinct endpoints because the reserved internal chains are disjoint. Keep the labels of all vertices of $S$, including the two endpoints of each chosen edge. Write $u,v$ for the endpoints on chain $q$, and designate $u$ as the anchor of the prefix path. Neither endpoint is specially assigned.

Pair the ordinary vertices across parities, reserving an ordinary pair containing $u$ and some opposite-parity vertex. If the number of ordinary vertices is odd, group three of the remaining ones into one triple with two of the majority parity and one of the other; pair all others. There are sufficient ordinary vertices of each parity: a reserved chain of length at least $4\Delta+7$ uses at least $4\Delta+7$ distinct vertices, even if returning, so each parity has at least $\lfloor M/2\rfloor\ge2\Delta+3$ core vertices before special assignments, and at least $\Delta+2\ge3$ after them. This suffices for the anchor pair and a triple if needed. If a triple is necessary, its majority parity is the parity of the first label of the remaining numerical interval. Indeed, before special assignments an odd-order core has one more vertex of the parity of $a$. Initial pairs preserve this imbalance and advance the first remaining label by an even amount, whereas in the odd-order odd-exterior case the initial triple removes the imbalance entirely. Order the ordinary groups arbitrarily except that the triple, if needed, comes last. Let $g=\lfloor h/(1000(M+q+1))\rfloor$. In the case with special assignments let $s_0$ be the largest special offset and put $b_0=a+s_0+1$. In the case without special assignments put $b_0=a+k_*$. Place the first slot of starts at $b_0+g+4$, of length $g$, and place all further slots consecutively with gaps of $g+4$ positions between them. The intervals of starts lie in $J$, with both end gaps sufficient to contain the packets. In detail, the total used length after $b_0$ is at most $(2M+1)(g+4)$, including a final gap and packet ends. The stated threshold, with a large enough constant, ensures
\[
 B+2+(2M+1)(g+4)<k_*,\qquad
 k_*+(2M+1)(g+4)<h/16.
\]
For example, the term $(2M+1)g$ is at most $h/500$, and $B+O(M)=o(h)$ uniformly as the threshold constant increases. Hence with special assignments every ordinary packet lies at positive offsets less than $k_*$ from $z=a$; without special assignments the first retained block is of order at least $k_*$. All the other retained blocks outside the special initial portion are of order at least $k_0$, since $g\ge k_0$. Choose starts of the parity of the lower endpoint of the remaining numerical interval (namely $a$ if no special labels were assigned, and $a+s_0+1$ otherwise). The intervening blocks are even: pairs remove two labels and the final triple, if present, removes three from an odd-order remainder.

Exclude any ordinary packet meeting a bad label for the prime windows, at most $30q$ starts per slot. Exclude also starts putting an endpoint of a retained block at a multiple of $Q_{k_0}$, at most two more (there is at most one such multiple in $J$). On the ordinary groups define the simple graph $F$ by joining two if some edge of $S$ joins their vertices. Each group has at most three vertices, so $F$ has maximum degree at most $3\Delta$. Apply the local packet lemma on $[a,a+D-1]$ with this $F$ and $B=2^{4\Delta+4}$, noting that $D\le h/7$ and $[a,a+D-1]$ does not contain zero. Assign labels to the chosen groups according to their prescribed parities. The start residues guarantee that all omitted odd labels avoid divisibility by three and five: in a triple the members divisible by three or five, if any, are even. All ordinary labels avoid primes from seven through $Y$.

Between distinct ordinary groups joined by an edge, the selection rules therefore exclude every common odd prime, and even vertices are independent. Within a pair or triple the differences are one or two, and a difference-two edge can only join its odd labels. For an edge from a positive-offset special label $z+d$ to an ordinary label $z+m$, we have $0<|m-d|<k_*$. If the special label is odd, its offset is a power of two (including the offset one when $z$ is even), so the initial-label observation gives coprimality. Otherwise its neighbor is odd; any common odd prime divides $d$ by the same observation and so is at most $B\le Y$, whereas the ordinary odd label avoids every such prime. Finally all neighbors of the exterior vertex carrying $z$ were specially assigned. It follows that the core labels form a coprime labeling of $S$. In particular the two root labels of each chosen cut edge cannot both be even.

\emph{The punctured prefix.}
The remaining labels in $J$ form even blocks. The ordinary retained blocks admit special boundary-edge Hamiltonian cycles by Theorem~\ref{thm:special-even-cycle}. In the case without special assignments the first block has order at least $k_*$ and its lower endpoint is not divisible by $Q_{k_*}$; its other endpoint is not divisible by $Q_{k_0}$ and hence not by $Q_{k_*}$. All other ordinary retained blocks have order at least $k_0$ and both endpoints are not divisible by $Q_{k_0}$, by the exclusions and the choice of $L$. In the case with special assignments the initial label $z$ is omitted and is the unique multiple of $Q_{k_0}$ in the prefix, so all retained blocks of order at least $k_0$ also satisfy the endpoint condition. If there are short blocks between exceptional reserved pairs, they also have the required cycles. For the odd-exterior even-order case the first block (if present) has offsets $2,\ldots,7$ and order six, and $Q_6=15$ divides $z$ but neither endpoint. Subsequent blocks have order $15b_j-2$, with endpoints at positive offsets at most $16b_j-1<Q_{15b_j-2}$ by~\eqref{eq:tadpole-primorial}. Their lengths are less than $B<k_*$, so $Q_{15b_j-2}\mid z$. For the odd-exterior odd-order case the initial triple is omitted, and if a subsequent reserved pair exists the first block is $z+3,\ldots,z+62$ of order sixty. Its endpoints are not divisible by $Q_{60}$ since $Q_{60}>2\cdot60^2>62$ and $Q_{60}\mid z$. The subsequent gaps have offsets $b_j+1,\ldots,16b_j-2$ of order $15b_j-2$; the same bound proves both endpoints nonmultiples, as $k_*>B$. The even-exterior initial pair causes no short interior blocks. In all the short special gaps just considered, the order is less than $k_*$, so the corresponding odd primorial divides $z$.

Join the cycles successively across every internal pair or triple omission. Ordinary pairs satisfy Lemma~\ref{lem:punctured-cycle-join}; ordinary triples have residue zero or four modulo five, satisfying Lemma~\ref{lem:triple-hole-join}. In the even-order odd-exterior special pairs the starts are two modulo three and three modulo five; in the odd-order odd-exterior special pairs they are zero modulo three and three modulo five, from the indicated exponents of two. Thus those joins also work. The initial reserved group is not between two blocks and needs no join. The resulting cycle has order $L$, precisely the number of new labels in the prefix. Open it by deleting the retained cross edge $\{x-1,x+2\}$ at the ordinary anchor pair. Begin at the one of these two labels numerically adjacent to the label of $u$, and finish at the other, denoted by $w_*$ (a numerical label, not the exceptional core vertex). All edges through the prefix are coprime, including the edge from $u$ to the first label. Since the cycle has even order, $w_*$ has the parity of the label of $u$. It is also in that ordinary packet and is not bad.

\emph{Completing all two-ended blocks.}
Delete all chosen cut edges from $S$. For each whole block $i<q$, its two sources are the two labels of its chosen cut edge in the core. For the suffix of chain $q$, the two sources are $w_*$ and the label of $v$. Every source is in the prefix and is not bad, by the choice of cut edges and the ordinary exclusions. Each pair of sources has at least one odd member, because $w_*$ has the parity of $u$ and each cut edge was an edge of $S$.

An even block has one even and one odd exterior endpoint. Assign an odd source to the half whose exterior endpoint is even, and assign the other source to the other half (if both are odd either assignment works). Use the designated prime triple for each half. At least two of its primes are coprime to the source, since it is not bad. They land centrally; their neighboring labels on the side required in Lemma~\ref{lem:directed-central-path} are distinct, and at most one can be divisible by $Q_{k_i}$ because that product exceeds the block order. Choose a jump avoiding this possible failure. The far endpoint of the half is nonexceptional by the earlier choice of $L$, and the landing is even whenever that far endpoint is even. Thus the directed-central-path lemma gives a Hamiltonian path from the landing to the inner endpoint of the half (using its reflected form for the first half). Join the two consecutive inner endpoints. Reading one path in reverse yields a coprime connection from one source to the other using the entire block. This includes the suffix from $w_*$ to the label of $v$, which, appended to the opened prefix, makes the required connection between $u$ and $v$ with exactly $T$ internal vertices. The other connections have exactly $t_i$ internal vertices. The pieces are disjoint except for their designated core ends and the single concatenation at $w_*$. All labels of the interval are used once.

The construction gives exactly the desired graph up to the immaterial choice of subdivision edge on each reserved chain. The conditions on $h$ consist of the packet-selection bounds with fixed $B,q$, elementary margins and finite exclusions, and prime windows of width a fixed positive fraction of $t_i$ in a bounded range of multiples of $t_i$ depending only on $q$. The latter hold uniformly for all $t_i\ge h$ by the prime number theorem. Increasing $C_{q,\Delta}$ absorbs these and the bounded special offsets, giving $h\ge C_{q,\Delta}(M+2)\log(M+2)$ as a sufficient threshold in the even case. Undo signed reflection.

For arbitrary increments, let $S'$ be obtained from $S$ by first lengthening each chain with odd $t_i$ by one vertex, leaving the others unchanged. Its order $M'$ satisfies $M\le M'\le M+q$; it has a leaf, maximum degree at most $\Delta$, and the same $q$ reserved chains, each of the required minimum length. Now $G$ is obtained from $S'$ by even increments $t_i'=t_i-(t_i\bmod 2)$. Lemma~\ref{lem:chain-exterior-invariance} gives $\mathcal A(S')\Longleftrightarrow\mathcal A(G)$. Since $q$ is fixed, enlarging the constant in the stated threshold makes each $t_i'\ge C_{q,\Delta}(M'+2)\log(M'+2)$ with the original even-case constant. The preceding construction applies to $S'$. This proves the assertion for all parities without a comparability assumption.
\end{proof}

In particular, the bound $O_{q,\Delta}(M^2/\log M)$ follows as well, since $(\log M)^2/M\to0$. The gain in the local packet lemma comes from counting possible differences in the two windows before summing over large primes.

\subsection{Even-cycle factors and the cactus exterior condition}

We next show that the extra condition can be eliminated throughout the cactus class, provided there is a leaf. This uses a structural assertion about maximum independent sets that is independent of the number-theoretic constructions.

\begin{lemma}[Choosing alternating sets on even-cycle factors]\label{lem:cactus-cycle-factor-choices}
Let a cactus graph have a collection of vertex-disjoint even cycles covering all its vertices, or covering all except one specified vertex $v$. There is an independent set consisting of an alternating half of the vertices on every designated cycle and, in the second case, avoiding every neighbor of $v$.
\end{lemma}
\begin{proof}
Contract each designated cycle to a single vertex, retaining $v$ as an uncontracted vertex when present, and retain all edges outside the designated cycles. The quotient is a cactus with no loops or parallel edges. Indeed a chord of a designated cycle would create a different cycle sharing an edge with it. Two edges between the same quotient vertices would likewise form another cycle using a nontrivial subpath of a designated cycle: at least one of the attachment points must differ, since the original graph is simple. Thus neither kind of edge can occur.

Further, any simple cycle of the quotient lifts to a cycle in the original graph by joining the two attachment points at each visited contracted vertex along its designated cycle (using the trivial path if the points coincide). If any two such attachment points differ on a designated cycle, the lifted cycle shares an edge with that designated cycle, contrary to the cactus property. Hence the two incident attachment points of a quotient cycle at each contracted vertex are always the same original vertex. Distinct quotient cycles cannot share an edge, since they lift to distinct cycles sharing the corresponding original edge in that case. The quotient is therefore a cactus.

Process each connected quotient component by its block-cut tree, rooting at $v$ in its component if present, and otherwise at an arbitrary contracted vertex. The blocks of a cactus are single bridges and cycles. In a component without $v$ choose either alternating half on the root cycle. In the component rooted at $v$ select no vertex at that root. Traverse the blocks outward. Each new block contains one already processed parent vertex and all its other vertices are new. For a bridge choose the alternating half on its new designated cycle to exclude the attachment vertex of that bridge. For a cycle block, at every new designated cycle exclude its common attachment vertex for the two incident edges of that block; the common point exists by the quotient-cycle observation. Then every connecting edge of the block has an excluded endpoint, regardless of the already fixed choice at the parent. This can be done independently for all new vertices, and the block-cut tree ensures none is assigned twice. Every edge incident to $v$ has its neighbor excluded, including when $v$ lies on a quotient cycle. The resulting chosen vertices on the original designated cycles form the asserted independent set.
\end{proof}

\begin{theorem}[Maximum independent sets and even-cycle factors in cacti]\label{thm:cactus-no-exchange-factor}
Let $G$ be a cactus, not necessarily connected. Suppose every maximum independent set of $G$ is $2$-dominating. Then
\[
 \alpha(G)\ge |V(G)|/2.
\]
Moreover the conjunction of equality and the stated $2$-dominating property holds if and only if $G$ has a spanning collection of vertex-disjoint even cycles.
\end{theorem}
\begin{proof}
We prove the inequality and the necessity of the factor in the equality case by induction on the order. The empty graph is allowed, with empty factor, and an isolated vertex has independence number greater than half its order. The property that every maximum independent set is $2$-dominating passes to each component, since maximum independent sets of a disjoint union are exactly unions of maximum independent sets in its components. Thus for a disconnected graph the induction inequalities sum, and equality implies equality and an even-cycle factor in every component. It remains to consider a connected graph with at least two vertices.

Suppose there is a leaf $w$ with neighbor $v$, and put $H=G-\{v,w\}$. Then $\alpha(G)=1+\alpha(H)$: one can choose a maximum independent set containing the leaf, and adjoining $w$ to any independent set of $H$ is possible. Furthermore $H$ inherits the $2$-dominating property of all maximum independent sets. If $I_H$ were a maximum independent set with an outside vertex having at most one neighbor in it, then $I_H\cup\{w\}$ would be maximum in $G$, and that vertex is not adjacent to $w$, a contradiction. By induction $\alpha(H)\ge |V(H)|/2$, proving the inequality for $G$.

If equality held here, induction would give a spanning even-cycle factor of $H$. Apply Lemma~\ref{lem:cactus-cycle-factor-choices} to the cactus $G-w$, whose cycles of that factor cover all vertices except $v$. Choose an alternating half on each factor cycle, avoiding every neighbor of $v$. (If $H$ is empty the choice is empty.) Adjoin $w$ to this set. Its size is $|V(G)|/2=\alpha(G)$, and $v$ is outside with just one selected neighbor, namely $w$. This contradicts the $2$-dominating property. Hence the inequality is strict whenever the graph has a leaf and every maximum independent set is $2$-dominating.

Now suppose the connected graph has no leaf, so its minimum degree is at least two. A leaf block in its block-cut tree must be a cycle, since a bridge at a leaf block would have a degree-one nonarticulation endpoint. If the entire graph is a cycle choose that cycle alone. In either case there is an end cycle $C$ with at most one articulation vertex. If $C$ is odd, any independent set has two adjacent unselected vertices on $C$, and at least one endpoint of such an edge is a nonarticulation vertex of degree two. That vertex is outside with at most one selected neighbor, contradicting the hypothesis even for a maximum independent set. Thus $C$ is even, of length $2k$.

Delete all the vertices of $C$ to form $H$. The independence number of $G$ is $k+\alpha(H)$: each independent set uses at most $k$ vertices on the cycle, and an alternating set of $k$ cycle vertices avoiding its possible articulation vertex is independent from all of $H$. The same alternating choice shows that if some maximum independent set of $H$ had a vertex outside with at most one selected neighbor, it would extend to a maximum set in $G$ with that same property (there are no edges from the selected cycle vertices to $H$). Hence $H$ inherits the hypothesis. The induction inequality proves $\alpha(G)\ge |V(G)|/2$. In the equality case $H$ has an even-cycle factor, and adjoining $C$ gives one for $G$. This completes the induction.

Conversely, if a spanning even-cycle factor exists, independent sets use at most half the vertices of each factor cycle. Lemma~\ref{lem:cactus-cycle-factor-choices}, with no exceptional uncontracted vertex, provides an independent half of the graph, so equality holds. Every maximum independent set must attain half on each of the even cycles, and such a set on an even cycle necessarily alternates. Every outside vertex then has two selected neighbors on its factor cycle. Thus every maximum independent set is $2$-dominating, as asserted.
\end{proof}

\begin{corollary}[No additional odd-exterior obstruction for cacti with leaves]\label{cor:cactus-exterior-automatic}
For a cactus graph $G$ with a leaf,
\[
 \mathcal A(G)\quad\Longleftrightarrow\quad
 \alpha(G)\ge\lceil |V(G)|/2\rceil .
\]
\end{corollary}
\begin{proof}
Only even order and equality require consideration. If condition 2 failed, every maximum independent set would be $2$-dominating. Theorem~\ref{thm:cactus-no-exchange-factor} would give a spanning even-cycle factor, which is impossible at a leaf. This proves the assertion.
\end{proof}

\subsection{Global classification with bounded cyclomatic number and leaves}

\begin{theorem}[Eventual criterion with bounded cyclomatic number and leaves]\label{thm:bounded-cycle-leaf-global}
Fix nonnegative $\beta$ and positive $\lambda$. There is an absolute order threshold depending only on $\beta,\lambda$ such that every connected simple graph $G$ above that threshold, with at least one and at most $\lambda$ leaves and cyclomatic number $|E(G)|-|V(G)|+1\le\beta$, is uniformly prime if and only if $\mathcal A(G)$ holds.
\end{theorem}
\begin{proof}
Necessity is Lemma~\ref{lem:odd-exterior-general}. Let $G$ have order $n\ge2$, $\ell$ leaves and actual cyclomatic number $c$. The degree sum identity gives
\[
 \sum_{\deg(v)\ge3}(\deg(v)-2)=\ell+2c-2 .
\]
In particular its maximum degree is at most $\lambda+2\beta$. Suppress degree-two vertices to retain leaves and branch vertices, recording the positive edge lengths of the chains. As before this description permits loops and parallel arcs, but the original expanded graph is simple. The number of retained vertices is at most $2\lambda+2\beta$ and the number of chains, equal to the number of retained vertices plus $c-1$, is at most $b=2\lambda+3\beta$. Only finitely many such suppressed profiles occur.

Here is a finite recursive order bound, which also proves existence without a subsequence argument. Put $\Delta_0=\lambda+2\beta$ and $R=4\Delta_0+7$. Take $C_{\lambda,\beta}$ sufficiently large that
$A(m)=\lceil C_{\lambda,\beta}(m+2)\log(m+2)\rceil$
dominates all thresholds of Theorem~\ref{thm:general-simultaneous-subdivisions} for $q\le b$, $\Delta\le\Delta_0$ and core order $m$. Set
\[
 D_0=R+2,\qquad D_{j+1}=D_j+R+2+A(1+bD_j),\qquad 0\le j<b .
\]
Suppose $\mathcal A(G)$ holds and $n>1+bD_b$. Since the order is $1-c$ plus the sum of all chain lengths, some chain length exceeds $D_b$. There are at most $b-1$ other chains, so at least one of the $b$ disjoint ranges $(D_j,D_{j+1}]$ contains no chain length. Retain all the chain lengths at most $D_j$. Shorten each chain length greater than $D_{j+1}$ to $R$ or $R+1$ of its parity, obtaining a simple graph $S$ of order at most $1+bD_j$. It has the original leaves, the same cyclomatic number and the same bound on maximum degree. The shortened chains have length at least four, so $\mathcal A(S)$ holds by Lemma~\ref{lem:chain-exterior-invariance}. The shortened chains serve as the reserved chains of Theorem~\ref{thm:general-simultaneous-subdivisions}. Each even increment back to $G$ exceeds $A(1+bD_j)$, hence meets its sufficient threshold. It follows that $G$ is uniformly prime. The displayed recursive bound is conservative, but proves the claimed absolute finite reduction.
\end{proof}

\begin{corollary}[Eventual independence characterization of bounded cactus graphs]\label{cor:bounded-cactus-global}
For each fixed pair $\lambda,\beta$, every sufficiently large connected cactus graph with at least one and at most $\lambda$ leaves and at most $\beta$ cycles is uniformly prime if and only if
\[
 \alpha(G)\ge\left\lceil |V(G)|/2\right\rceil .
\]
In particular the sole independence criterion extends from the tree and unicyclic cases to any fixed number of cactus cycles.
\end{corollary}
\begin{proof}
The number of cycles in a cactus is its cyclomatic number: deleting one edge from each cycle leaves a connected acyclic graph, since its cycles are edge-disjoint and each deleted edge has an alternative path on its own cycle. Thus Theorem~\ref{thm:bounded-cycle-leaf-global} applies. Corollary~\ref{cor:cactus-exterior-automatic} reduces $\mathcal A(G)$ to the displayed inequality. Necessity is also universal.
\end{proof}

For unrestricted graphs the extra condition is indispensable already at cyclomatic number two. The join of a two-vertex clique and two independent vertices (the graph with two triangles sharing an edge) has independence number two, attained only by the two independent vertices. Attach an even pendant path of length $2j$ at one of the latter vertices. The resulting connected graph has exactly one leaf and cyclomatic number two, and its independence number is $j+2$, half its order. In any maximum independent set both original independent vertices must be selected and the appended path must alternate. Each outside vertex consequently has at least two selected neighbors. By Lemma~\ref{lem:odd-exterior-general} none of these graphs is uniformly prime. Thus the cactus restriction, or the explicit additional exterior condition of the general theorem, cannot be discarded even for a fixed bound on the number of cycles.

\section{Growing cores: obstructions, triangle bouquets and degree bounds}\label{nav:sec:growing-cactus-cores}

The fixed bound on the cyclomatic number in Theorem~\ref{thm:bounded-cycle-leaf-global} cannot simply be removed. Even within the cactus class, a single vertex may belong to arbitrarily many cycles. We first use the order-dependent maximum-degree obstruction from the prime-covering function of Chapter~\ref{nav:chap:prime-cover-typical}.

Theorem~\ref{thm:prime-cover-degree} already establishes that $\Delta(G)\le N-\lfloor N/x\rfloor$ when $N\le Y(x)$, and that $N-\Delta(G)\gg\log N\log\log\log N/\log\log N$ for sufficiently large uniformly prime graphs. We apply this to a cactus family.

Let $W_{j,t}$, for $j,t\ge1$, be the cactus obtained from $j$ triangles sharing a common vertex $v$ but otherwise disjoint, by attaching one path of length $t$ at $v$. Its order is $N=2j+t+1$, its cyclomatic number is $j$, its maximum degree is $2j+1=N-t$, and it has just one leaf. Ordinary prime labeling is immediate: assign $1$ to $v$, the consecutive pairs $2i,2i+1$ to the outer triangle vertices, and the remaining labels consecutively along the terminal path. Uniform primality is quite different.

\begin{theorem}[Triangle bouquets with a terminal path: sharp small cases and a growing obstruction]\label{thm:bouquet-obstruction}
For $W_{j,t}$ the independence obstruction is satisfied exactly when $t$ is odd. Moreover:
\begin{enumerate}
\item For $1\le j\le7$, $W_{j,t}$ is uniformly prime exactly when $t$ is odd.
\item For $t=1$, $W_{j,1}$ is uniformly prime exactly when $j\le7$.
\item If $N\le Y(x)$ and $t<\lfloor N/x\rfloor$, then $W_{j,t}$ is not uniformly prime. Thus for each fixed positive odd $t$ it is not uniformly prime for all sufficiently large $j$. More generally uniform primality at sufficiently large $N$ requires
\[
 t\ge c\,\frac{\log N\,\log\log\log N}{\log\log N}.
\]
\end{enumerate}
\end{theorem}
\begin{proof}
Omitting $v$, we can take one vertex in each triangle and $\lceil t/2\rceil$ vertices on the path. Including $v$ gives at most $1+\lfloor t/2\rfloor$, which is no larger. Therefore $\alpha(W_{j,t})=j+\lceil t/2\rceil$, giving the parity criterion.

For $t=1$ the hub is universal, so the Pillai--Brauer theorem excludes every $N=2j+2\ge18$ (see the star classification in~\cite{tree:ZhangLi2026}). When $j\le7$, in every interval of length $2j+2\le16$ there is a label coprime to all the others. Denote it by $h$. It must be odd: there are at least two even labels. Assign $h$ to the hub. The intervals strictly below and above $h$ have opposite length parities. The odd-length side has an even exterior endpoint. Assign that exterior label to the leaf, and partition all remaining labels, separately on the two sides, into consecutive pairs, assigning them to the $j$ triangle pairs in any order. All triangle edges are coprime by the universal property of $h$ and consecutiveness of each pair. This also gives the leaf at the even exterior endpoint on every such interval.

For a larger odd $t$, the full order is even. Use the last $2j+2$ labels of an even-start interval, or the first $2j+2$ of an odd-start interval, for the construction just described. The even endpoint assigned to the leaf faces the unused labels. The other $t-1$ vertices of the terminal path can thus be labeled by those labels consecutively outwards from this endpoint. This proves part 1, and part 2 follows as above. Part 3 follows from Theorem~\ref{thm:prime-cover-degree} with $\Delta(W_{j,t})=N-t$.
\end{proof}

There is also a small explicit certificate with a nonunit odd tail. The graph $W_{62,3}$ has order $128$ and hub degree $125$. Take
\[
 a=734884050731548009928489388788983880085308658231 .
\]
Direct reduction modulo the primes at most $31$ shows that every label of $[a,a+127]$ has such a prime divisor except at the offsets
$8,16,22,38,46,50,58,86,92,112$. Every label having a prime divisor at most $31$ shares a prime with at least three other labels in this interval. For the remaining offsets, the following table gives three distinct other offsets sharing a factor greater than one with the specified label:
\[
\begin{array}{r|rrr@{\qquad}r|rrr}
 i&\multicolumn{3}{c}{\text{witnesses}}&
 i&\multicolumn{3}{c}{\text{witnesses}}\\\hline
 8&67&121&126&50&3&97&123\\
 16&117&123&125&58&5&111&125\\
 22&105&119&125&86&4&45&127\\
 38&1&75&112&92&3&21&31\\
 46&3&89&125&112&1&38&75
\end{array}
\]
These assertions are checked by $\gcd(a+i,a+k)=\gcd(a+i,|k-i|)$, and the supplementary verification program also checks all $128$ labels directly. Thus the maximum degree of this interval's coprimality graph is at most $124$, and $W_{62,3}$ is not uniformly prime.

Consequently the bounded-leaf version of Corollary~\ref{cor:bounded-cactus-global} without a bound on cycles is false, even for one leaf, even order, and independence number exactly half the order. This is an arithmetic obstruction beyond both conditions of $\mathcal A(G)$, which hold by Corollary~\ref{cor:cactus-exterior-automatic}. The following construction gives a linear sufficient bound on the path length in terms of the number of triangles, without assuming a uniformly prime contiguous seed.

\subsection{A growing-core construction for triangle bouquets}

An odd integer divisible by every small odd prime can be exceptionally restrictive at an exterior position. In the following selection lemma we exploit the many possible powers of two connecting the hub to that position. This removes the exponential dependence on the degree in the exceptional assignment of Theorem~\ref{thm:eventual-even-attachment} for this particular family.

\begin{lemma}[Compatible pairs at a smooth odd exterior]\label{lem:bouquet-dyadic-pairs}
Let $N$ tend to infinity, put $K=\max\{100,2\lceil\log(2N)\rceil\}$, and suppose $z$ is odd with $Q_K\mid z$. In the interval $[z,z+N-1]$, let $J$ be any subinterval of length at least $N/5$. There is an absolute $c_0>0$ with the following property, uniformly in $z$ and $J$. Among
\[
 b=2^{4u-1},\qquad u\ge1,\qquad b\le K/2,
\]
even after excluding one choice of $b$, we may select one for which $h=z+b$ is coprime to $z,z+1$, and at least $c_0N$ starts $x\equiv11\pmod{30}$ in $J$ with $x+1\in J$ satisfy
\[
 \gcd(h,x)=\gcd(h,x+1)=1.
\]
The assertion holds for signed intervals as well.
\end{lemma}
\begin{proof}
Every candidate $h=z+b$ is odd, is coprime to $z$ since $b$ is a power of two, and is coprime to $z+1$: every prime dividing $b-1$ is odd and smaller than $K$, so divides $z$ and not $z+1$. None of the odd primes less than $K$ divides $h$. Let $d$ denote the number of candidate powers. As $N\to\infty$,
\[
 d\sim \frac{\log\log N}{4\log2}.
\]
A prime $p\ge K$ divides at most one of the candidate $h$'s, since their positive differences are less than $K$. For any fixed $0<\delta<1$, put $Y_0=N^\delta$ and define
\[
 S_b=\sum_{\substack{K\le p<N,\ p\mid z+b}}\frac1p,
 \qquad
 T_b=\sum_{\substack{Y_0<p<N,\ p\mid z+b}}\frac1p
\]
where primes only are summed. Mertens' prime reciprocal estimate gives
\[
 \sum_b S_b\le\log\log N+O(1),
 \qquad
 \sum_b T_b\le\log(1/\delta)+O(1).
\]
In particular the first average is less than $4$ for all sufficiently large $N$. At least three quarters of the candidates have $S_b\le16$; after the one exclusion, at least $d/2$ remain, for large $N$. Some remaining candidate has $T_b=O_\delta(1/d)=o(1)$. All these estimates are uniform in the translation. We now fix $\delta$ small enough to make the following finite inclusion--exclusion argument work, and use that candidate.

Write $\mathcal P$ for the primes in $[K,Y_0]$ dividing $h$. For an $x$ in the progression $11\pmod{30}$, the two forbidden classes modulo a prime in $\mathcal P$ are $0,-1$. Their product-model avoidance density is
\[
 D=\prod_{p\in\mathcal P}(1-2/p)\ge\exp(-4S_b)\ge e^{-64},
\]
using $p\ge K\ge100$. Choose a fixed positive odd integer $r$ so large that
$\sum_{i>r}32^i/i!<e^{-64}/4$, and now set $\delta=1/(2r)$. The truncated inclusion--exclusion expression through degree $r$ is a lower bound for the count of permissible starts. For a subset of $i$ primes, the corresponding count of starts satisfying all $i$ forbidden conditions is the interval length divided by $30$ times $\prod(2/p)$, with error at most $2^i$, by the Chinese remainder theorem. The total counting error for $i\le r$ is $O_r((1+Y_0)^r)=O_r(\sqrt N)$. The omitted absolute product-model terms are bounded by $\sum_{i>r}(2S_b)^i/i!\le\sum_{i>r}32^i/i!$. Applying the count to $J$ with its last position removed, we obtain at least a positive absolute constant times $N$ starts avoiding the primes of $\mathcal P$.

Primes $p>Y_0$ and $p<N$ dividing $h$ can strike at most $2(N/p+1)$ starts each. By the bounds on $T_b$ and $\pi(N)$, their union excludes at most $2NT_b+2\pi(N)=o(N)$ starts. Any common prime divisor of $h$ and a distinct label in the full interval is less than $N$. Here $h$ itself cannot be used as one of the pair labels in a count of coprime starts; remove the at most two starts involving $h$. The prime two is harmless since $h$ is odd. Thus at least $c_0N$ starts remain for an absolute positive $c_0$ and all sufficiently large $N$, as asserted. Every counting argument uses residue classes and absolute differences only, so it also applies to signed intervals.
\end{proof}

\begin{theorem}[Linear terminal length for triangle bouquets]\label{thm:bouquet-linear}
There is an absolute constant $C$ such that for every $j\ge1$ and every odd positive $t$ with
\[
 t\ge Cj,
\]
the cactus $W_{j,t}$ is uniformly prime. In particular this gives uniformly prime one-leaf cacti with unbounded numbers of cycles, without imposing a bounded-core hypothesis.
\end{theorem}
\begin{proof}
We prove sufficiency when $N=2j+t+1$ is sufficiently large and $j\le c_1N$ for a sufficiently small absolute $c_1>0$. The displayed bound on $t$ implies these conditions after increasing $C$.

Take any interval of $N$ consecutive positive labels, and take $K$ as in Lemma~\ref{lem:strong-primorial-k}. Thus $K=O(\log N)$ and $Q_K>N-1$. There is at most one multiple of $Q_K$ in the full interval, called exceptional. By signed reflection orient the interval $[a,A]$ so that if an endpoint is exceptional it is at the lower end when odd, and the upper end when even. In particular $a$ is exceptional only if odd, and $A$ only if even. Choose an even $L\in[N/4,N/3]$ so that neither $a+L-1$ nor $a+L$ is exceptional; at most two choices are excluded. The prefix $[a,a+L-1]$ and suffix $[a+L,A]$ both have even orders. Take two distinct odd primes $p_1,p_2$ in
\[
 [L+2K,\ N-L-2K].
\]
The prime number theorem supplies them since the window has width at least $N/3-4K$ and both endpoints are of order $N$. Their product exceeds $N-1$. For a label $y$ in the prefix with $\gcd(y,p_i)=1$, the jump $y+p_i$ lands in the suffix at distance at least $2K$ from both its endpoints.

We reserve a pair consisting of the odd hub label $h$ and a consecutive even auxiliary label. In the prefix every other omitted pair will provide the two outer vertices of one triangle, and its start $x$ has the parity of $a$ and satisfies
\[
 x\not\equiv1\pmod3,\qquad x\not\equiv2\pmod5.
\]
For every ordinary triangle pair we require $\gcd(h,x)=\gcd(h,x+1)=1$. We construct the omissions in two cases.

\emph{Ordinary lower endpoint.}
When $a$ is not exceptional, choose $h$ in a central subinterval of the prefix of length at least a fixed positive fraction of $N$, with $h\equiv11\pmod{30}$ if $a$ is odd, and $h\equiv7\pmod{30}$ if $a$ is even. By the candidate abundance in the proof of Lemma~\ref{lem:good-exceptional-roots}, there are $\gg N/(\log N)^2$ choices with at most $O(\sqrt N)$ noncoprime neighbors in the full interval. The lemma is applicable to a signed interval by negating its labels and the prescribed residue if needed. The hub pair start is $x_*=h$ when $a$ is odd and $x_*=h-1$ when $a$ is even. In the first case $x_*\equiv11\pmod{30}$ and in the second $x_*\equiv6\pmod{30}$. Both obey the required join conditions. Exclude choices for which $x_*-1$ or $x_*+2$ is exceptional, or the auxiliary label is divisible by both $p_1,p_2$. There are at most three such choices. A hub remains.

Now use potential triangle pair starts congruent to $11$ modulo $30$ if $a$ is odd, or $6$ modulo $30$ if even, in the prefix. Exclude the first and last $K+2$ positions and those within distance $K+2$ of $x_*$, the at most two starts with exceptional boundary neighbors $x-1$ or $x+2$, the starts containing $h$, and all starts for which a pair member is not coprime to $h$. Only $O(K+\sqrt N)$ starts are lost. Indeed the pairs of the prescribed start parity are disjoint, and every label not coprime to $h$ excludes at most one such pair. There are still $\gg N$ possible starts. Take any $j$ of them, which is possible for sufficiently small $c_1$. All these starts, including the hub pair start, belong to a single residue class modulo $30$, so their mutual distances are at least $30$. Hence the interior retained blocks have even orders at least $28$; the first and last blocks have order at least $K$ by the trimming. Crucially, every interior boundary point of a retained block has the form $x-1$ or $x+2$, where $x\not\equiv1\pmod3$. Such a point is not divisible by three, and therefore not divisible by any $Q_m$ for $m\ge4$. Thus the internal blocks need no logarithmic length reserve: the join residue itself ensures Hamiltonicity.

\emph{Odd exceptional lower endpoint.}
Here $z=a$ is odd and $Q_K\mid z$. Assign $z,z+1$ to the outer vertices of one triangle; their hub must be coprime to both. Apply Lemma~\ref{lem:bouquet-dyadic-pairs} with
$J=[z+2K+2,z+L-K-3]$, which has length at least $N/5$ for sufficiently large $N$. Exclude the at most one candidate $b$ for which $z+b+1$ is divisible by both jump primes. Use the selected $h=z+b$ with auxiliary $h+1$, and remove this hub pair. Its start $h$ is two modulo three and three modulo five, since $b=2^{4u-1}$ and $Q_K\mid z$. The initial triangle consumes $z,z+1$, leaving the short even block $[z+2,z+b-1]$ of order $b-2\ge6$. Its endpoints are not divisible by $Q_{b-2}$: that product divides $z$, exceeds $b-1$ by~\eqref{eq:tadpole-primorial}, and neither positive offset $2,b-1$ is zero. We have $\gcd(h,z)=\gcd(h,z+1)=1$ by the selection lemma. From the $\ge c_0N$ compatible pair starts in $J$, choose any $j-1$ for $c_1$ sufficiently small. They belong to a single residue class modulo $30$, obey the join conditions, and are separated from the hub pair by more than $K+2$. All subsequent retained blocks have even orders at least four. Their endpoints at the omissions are nonmultiples of three by the same observation as in the ordinary case. The last block has order at least $K$ by trimming, and the upper prefix endpoint was kept nonexceptional by the choice of $L$.

\emph{Completing the labelings.}
In both cases give each nonhub triangle its reserved consecutive pair of labels. (In the exceptional case this includes the initial pair.) These pairs are disjoint, their two members are coprime to each other, and both are coprime to $h$. Every retained block in the prefix has a special boundary-edge Hamiltonian cycle by Theorem~\ref{thm:special-even-cycle}. For blocks of order at least $K$ with exterior endpoints of the prefix, this follows from nondivisibility by $Q_K$. For the interior blocks it follows from their endpoints being nonmultiples of three, and the initial short block of the exceptional construction was also verified separately. Merge the cycles across the omitted pairs, including the hub pair, using Lemma~\ref{lem:punctured-cycle-join}. In the exceptional case no merge is needed across the initial triangle pair. The resulting even cycle on the complement of the $j+1$ omitted pairs contains the edge $\{x_*-1,x_*+2\}$ across the hub pair. Open at that edge. Begin from its endpoint numerically consecutive to the hub and traverse to the other endpoint, which is consecutive to the auxiliary label. Prepend the hub and append the auxiliary label $y$. This is a coprime path, with hub odd and $y$ even.

The auxiliary label is coprime to at least one jump prime $p_i$ by its selection. Jump to $y+p_i$ in the suffix, an odd central landing. If both suffix endpoints are nonexceptional, its Hamiltonian cycle, opened at the landing, gives a spanning path starting there. If one is exceptional, it must be the upper endpoint $A$ and even. The odd-landing clause of Theorem~\ref{thm:central-even-path} gives the spanning path in this case too. Append this path, using every suffix label exactly once. The full path, not counting its hub, has
\[
 (L-2(j+1))+1+(N-L)=N-2j-1=t
\]
vertices. Its only shared vertex with the triangles is the hub; every interval label is used exactly once. Undo the signed orientation. All the estimates and the choices of $c_1,C$ are uniform over the starting interval, which proves uniform primality.
\end{proof}

Theorems~\ref{thm:bouquet-obstruction} and~\ref{thm:bouquet-linear} give a quantitative window between a necessary growing tail of order at least $\log N\log\log\log N/\log\log N$ and a sufficient odd tail of order $j$. The counterexamples have unbounded maximum degree.

\subsection{A linear long-path theorem for bounded-degree growing cores}

The preceding argument for triangle bouquets suggests a different way of distributing a large core. The earlier pair selection requires all different packets to be mutually compatible, but the graph imposes coprimality only between adjacent vertices. If the core has bounded maximum degree, a shared positive-density pool of packets with few conflicts per packet suffices. We first deal with the positive-offset assignments that may be necessary at a smooth odd exterior.

\begin{lemma}[Several compatible dyadic pairs at an odd exterior]\label{lem:dyadic-pair-reciprocal-control}
Fix a nonnegative integer $d_0$ and $0<\delta<1$. Let $N$ be sufficiently large, $K=\max\{100,2\lceil\log(2N)\rceil\}$, and let $z$ be an odd integer divisible by $Q_K$. One can choose $d_0$ distinct offsets
\[
 b=2^{4u-1},\quad u\ge1,\quad b\le K/2,
\]
such that the set $\mathcal P$ of primes $7\le p<N$ dividing at least one selected label $z+b$ or $z+b+1$ satisfies
\[
 \sum_{p\in\mathcal P}\frac1p\le B_{d_0},
 \qquad
 \sum_{\substack{p\in\mathcal P,\ p>N^\delta}}\frac1p=o(1).
\]
Here $B_{d_0}$ is a constant depending only on $d_0$ (not on $\delta$), and the convergence is uniform in $z$ for fixed $d_0,\delta$.
\end{lemma}
\begin{proof}
Write $D$ for the number of available offsets; $D\sim\log\log N/(4\log2)$. For each offset $b$, let $S_b$ be the reciprocal sum of the primes $7\le p<N$ dividing either of its two labels, and $T_b$ the same sum restricted to $p>N^\delta$. At a prime $p\ge K$, at most one of all the labels $z+b,z+b+1$ is divisible by $p$: their distinct offsets lie in an interval of length less than $K$. Thus the contribution of these primes to $\sum_b S_b$ is at most $\log\log N+O(1)$ by Mertens' theorem.

For $7\le p<K$, the odd member $z+b$ is indivisible by $p$; the even member $z+b+1$ is divisible by $p$ exactly if $2^{4u-1}\equiv-1\pmod p$. Let $e_p$ be the multiplicative order of two modulo $p$. Since $p\mid 2^{e_p}-1$, we have $e_p\ge\log_2(p+1)$. Among the $D$ consecutive permitted exponents of step four there are either no solutions to the displayed congruence or at most $4D/e_p+1$ solutions. The contribution of all such primes to the average of $S_b$ is therefore at most
\[
 4\sum_{p\ge7}\frac1{p\log_2(p+1)}
       +\frac1D\sum_{7\le p<K}\frac1p=O(1).
\]
The first sum converges by the prime-counting upper bound (or partial summation), and the second term tends to zero. Hence the full average of $S_b$ is bounded by an absolute constant $B$. At least half of the offsets have $S_b\le2B$.

For large $N$, $N^\delta>K$. The distinct-offset observation and Mertens' estimate give $\sum_b T_b\le\log(1/\delta)+O(1)$. Among the offsets with $S_b\le2B$, the $d_0$ smallest $T_b$'s are each $O_{d_0,\delta}(1/D)$: for the $d_0$-th smallest there are at least $D/2-d_0+1$ values no smaller than it. Choose these offsets. Their union of primes has the asserted bounds with $B_{d_0}=2Bd_0$. The empty selection is allowed, and all estimates depend only on residues and differences, so signed intervals are permitted.
\end{proof}

\begin{lemma}[A dense packet reservoir for a bounded-degeneracy constraint graph]\label{lem:bounded-degree-packet-reservoir}
Fix integers $D_0,d_0\ge0$ and a constant $\kappa>0$. In an interval of $N$ consecutive integers let $J$ be an internal candidate interval of length at least $\kappa N$, allowing the four-label packets $[x-1,x+2]$ for its admissible starts. Prescribe the parity of $x$, and exclude a bounded number of starts. The following assertion holds uniformly for all sufficiently large $N$.

There is a constant $c>0$, depending only on $D_0,d_0,\kappa$, such that any graph of at most $cN$ vertices and degeneracy at most $D_0$ can be assigned distinct packet starts in $J$ with these properties:
\begin{enumerate}
\item $x\equiv1\pmod5$, and the even member of the omitted pair $x,x+1$ is divisible by three;
\item whenever two vertices of the constraint graph are adjacent, no prime $p\ge7$ divides a label of both of their assigned packets;
\item if the full interval begins at an odd $z$ divisible by $Q_K$, where $K$ is as in Lemma~\ref{lem:dyadic-pair-reciprocal-control}, we may in addition prescribe $d_0$ exceptional pairs from that lemma, chosen jointly with the ordinary packets, and require that no prime $p\ge7$ divides labels in both an exceptional pair and an ordinary packet. All ordinary packets must lie outside those exceptional pairs, for example by taking $J$ beyond $z+K$.
\end{enumerate}
The third condition is optional; in its absence take $d_0=0$.
\end{lemma}
\begin{proof}
The parity and residue conditions fix one class modulo thirty: $6$ for even starts and $11$ for odd starts. Fix a large constant $Y\ge11$, to be chosen in terms of the fixed parameters. Exclude all four packet residues that would make one of $x-1,x,x+1,x+2$ divisible by any prime $7\le p\le Y$. The resulting periodic set of starts has density
\[
 d_Y=\frac1{30}\prod_{7\le p\le Y}(1-4/p)
       \asymp(\log Y)^{-4}.
\]
This follows from the Chinese remainder theorem and Mertens' product estimate, since the product of the ratios to $(1-1/p)^4$ converges to a positive constant.

When exceptional pairs are prescribed, use Lemma~\ref{lem:dyadic-pair-reciprocal-control}. Choose a fixed odd truncation order $r$ so large that $\sum_{i>r}(4B_{d_0})^i/i!<e^{-8B_{d_0}}/4$ (for $d_0=0$ no extra primes are needed), and set $\delta=1/(2r)$. For the additional primes $Y<p\le N^\delta$ dividing an exceptional pair, exclude the four forbidden residues of each. Their product-model density is at least $e^{-8B_{d_0}}$, since $p>Y$. As in Lemma~\ref{lem:bouquet-dyadic-pairs}, the odd-order Bonferroni truncation is a lower bound; for a subset of $i$ extra primes its main term, within the fixed periodic base set, is $|J|d_Y\prod(4/p)$. Its counting error is at most a constant depending on $Y$ times $4^i$. The total error through degree $r$ is $O_{Y,r}(N^{1/2})$. The omitted product-model terms have total absolute value at most the factorial tail just specified. The primes greater than $N^\delta$ dividing exceptional labels exclude at most $4N\sum 1/p+4\pi(N)=o(N)$ starts by the selection lemma. Common primes of distinct labels of the full interval are all less than $N$. Hence, after all these exclusions, and those at the boundaries, at least
\[
 dN,\qquad d=\kappa d_Y e^{-8B_{d_0}}/4
\]
ordinary starts remain for all sufficiently large $N$. Without exceptional labels the same lower bound follows directly from periodicity with $B_0=0$. We can require the ordinary packet region to be disjoint from the exceptional pairs, as in the statement.

Form a conflict graph on the surviving starts, joining two if an odd prime greater than $Y$ divides labels in both packets. Distinct packets are disjoint, since their starts lie in a single class modulo thirty. For each prime $p>Y$, at most $N/p+1$ packets meet a multiple of $p$. Summing over primes less than $N$ bounds the number of conflict edges by
\[
 E\le\frac12\sum_{Y<p<N}(N/p+1)^2
       =O(N^2/Y+N\log\log N).
\]
The constants in this bound are absolute. Choose the fixed $Y$ sufficiently large that the first term is at most $d^2N^2/(100(D_0+1))$ after absorbing its absolute constant; this is possible because $d\asymp_{d_0,\kappa}(\log Y)^{-4}$. Enlarge the lower bound on $N$ so that $2E\le d^2N^2/(25(D_0+1))$. Delete all starts of conflict degree greater than $dN/(4(D_0+1))$. The sum of the degrees is $2E$, so fewer than $dN/2$ starts are deleted. The remaining pool has at least $dN/2$ starts, each with at most $dN/(4(D_0+1))$ conflicts.

Take $c=d/8$. Assign the constraint vertices in a degeneracy order with at most $D_0$ earlier neighbors at each vertex. At each step exclude already used starts (at most $cN$) and the conflicting starts of previously assigned neighbors (at most $D_0dN/(4(D_0+1))$). This removes less than $dN/2$ starts, so a choice remains. All primes up to $Y$ were excluded from the packets and conflicts at larger primes were excluded across constraint edges, giving the assertion. All constants and counting estimates are uniform in the translation of the interval.
\end{proof}

\begin{theorem}[Linear even-path threshold for bounded-degree cores]\label{thm:linear-bounded-degree-pendant}
For each fixed maximum degree bound $\Delta$ there is a constant $C_\Delta$ with the following property. Let $H$ be any nonempty simple graph of order $M$ and maximum degree at most $\Delta$, and let $v$ be any specified vertex. For every positive even $s$ with $s\ge C_\Delta M$, the graph $H_v(s)$ obtained by attaching an $s$-edge pendant path at $v$ is uniformly prime if and only if
\[
 \alpha(H)\ge\lceil M/2\rceil,
\]
and, when $M$ is even, the alternative in~\eqref{eq:eventual-even-criterion} holds. In particular the sufficient threshold of Theorem~\ref{thm:eventual-even-attachment} can be replaced by a linear one for each fixed $\Delta$, even as the graph $H$ varies with its order.
\end{theorem}
\begin{proof}
Necessity for every even $s$ was proved in Theorem~\ref{thm:eventual-even-attachment}. For sufficiency put $N=M+s$, and choose $K$ as in Lemma~\ref{lem:strong-primorial-k}, so $Q_K>N-1$ and $K=O(\log N)$. Throughout take $N$ sufficiently large in terms of $\Delta$ and $M\le c_\Delta N$ for a sufficiently small positive $c_\Delta$. The displayed sufficient length implies both conditions with one constant $C_\Delta$. Call the at most one multiple of $Q_K$ in the interval exceptional. Signed reflection is allowed.

\emph{Ordinary layout.} Exclude temporarily the case of even $M$, an odd exceptional exterior label and a root belonging to every independent set of size $M/2$. Orient an exceptional exterior label to the upper endpoint of the interval $[a,A]$. Choose an even $L\in[N/4,N/3]$ so that $a+L-1,a+L$ are not exceptional. The prefix of order $L$ has nonexceptional endpoints, and the suffix has length $N-L$. Choose two distinct odd primes $p_1,p_2$ in the common jump window $[L+2K,N-L-2K]$, which exists for large $N$ by the prime number theorem. Their product exceeds $N-1$, so there is at most one label in the entire interval divisible by both. A jump by either prime from the prefix lands in the suffix with margins at least $2K$.

Choose the parities of the core vertices exactly as in the ordinary case of Theorem~\ref{thm:eventual-even-attachment}. For even $M$, choose an independent set $I$ of size $M/2$ to receive even labels; if the upper endpoint is odd exceptional, choose $I$ avoiding $v$. For odd $M$ and even $a$, choose $I$ of size $(M+1)/2$ and mark one member $u$. For odd $M$ and odd $a$, choose $I$ of size $(M-1)/2$ avoiding $v$, possible by the independence hypothesis, and mark $u=v$. Pair the even and odd vertices arbitrarily, leaving just $u$ unpaired in the odd-order case; formally pair it with an auxiliary symbol of the opposite parity. Form a constraint graph on these pairs by joining any two containing endpoints of a core edge. In the odd-order case also join the auxiliary pair to the pair containing $v$ if distinct. The constraint graph has maximum degree at most $2\Delta+1$ and $\lceil M/2\rceil$ vertices.

Apply Lemma~\ref{lem:bounded-degree-packet-reservoir} with no exceptional pairs to starts in the prefix at distance at least $K+2$ from its ends, excluding any packet containing the label divisible by both jump primes (at most one packet of the prescribed class). Its candidate interval has length at least $N/5$ for large $N$. Prescribe start parity $a$. Since $M\le c_\Delta N$, the constraint graph fits in the reservoir. Assign each pair its labels $x,x+1$ by parity. In the odd-order case the marked vertex gets $x$ and the auxiliary symbol gets $x+1$. Ordinary odd core labels are prime to three and both core pair members are prime to five. At primes at least seven the packet reservoir excludes conflicts on every constraint edge; within a pair the labels are consecutive. Prime two is harmless on edges since the even-labeled vertices are independent. Thus all core edges are coprime.

The omitted pairs have starts in one class modulo thirty, so the intervening blocks have even orders at least $28$. Every endpoint bordering an omission is $x-1$ or $x+2$, hence prime to three since $x\not\equiv1\pmod3$. The first and last retained blocks have lengths at least $K$ and the exterior prefix endpoints were nonexceptional. Thus every block has the special Hamiltonian cycle of Theorem~\ref{thm:special-even-cycle}. Use Lemma~\ref{lem:punctured-cycle-join} across all omissions, obtaining an even coprime cycle on their complement in the prefix.

If $M$ is even, open the cycle at the cross edge of the pair of $v$, beginning at its endpoint consecutive to $v$'s label, and traverse up to its other endpoint $w$. The first attachment is consecutive and the terminal $w$ has the parity of $v$'s label. Our exclusions give a prime jump from $w$ to a central label in the suffix.

If $M$ is odd, open the cycle across the auxiliary pair $x,x+1$, beginning at $x-1$ and ending at $x+2$. The first label is coprime to the root: if root and marked vertex coincide it is consecutive; otherwise this can arise only for even $a$, when $x-1$ is odd and the extra constraint edge ensures coprimality at primes at least seven. At three $x-1$ is indivisible, and the root's label avoids five. Append the auxiliary label $x+1$ consecutively, and use a prime jump from this label to the suffix. The landing is even if $a$ is even and odd if $a$ is odd.

For even $M$ the suffix has even order. If neither endpoint is exceptional it is Hamiltonian and can be opened at any landing. If its upper endpoint is even exceptional, Theorem~\ref{thm:central-even-path} allows either landing parity; if odd exceptional our root was odd, making the landing even, which that theorem permits. For odd $M$ the suffix has odd order. If $a$ is even, the landing is even and the central endpoint theorem applies. If $a$ is odd, the suffix is an odd-start odd interval and is Hamiltonian by Theorem~\ref{thm:interval-hamiltonicity}. All cases complete the path through the suffix, with every noncore label used once, hence exactly $s$ path vertices.

\emph{Odd exceptional exterior with a forced even root.} Here $M$ is even and the second alternative in~\eqref{eq:eventual-even-criterion} supplies an independent half $I$ and an outside vertex $w$ with at most one neighbor in $I$. Orient to put the exceptional odd integer $z=a$ at the lower endpoint. Every such $I$ contains $v$. Assign $z$ to $w$. Assign $z+1$ to an even-class vertex $u$, taking the neighbor of $w$ in $I$ if there is one, and any member of $I$ otherwise.

Mark all odd-class vertices other than $w$ adjacent to either $w$ or $u$; there are $d_0\le2\Delta$ of them, and at most $M/2-1$. Give these vertices the odd labels $z+b$ from the $d_0$ exceptional pairs selected by Lemma~\ref{lem:bounded-degree-packet-reservoir}, assigning the partners $z+b+1$ to any distinct remaining even-class vertices. This labels every neighbor of both $w$ and $u$. The initial pair uses consecutive labels. All edges of $w$ to its marked odd neighbors use differences that are powers of two. For $u$ and the other assigned vertices, every odd prime dividing a difference between the positive offsets is less than $K$ and divides $z$, but no odd prime divides an odd vertex's offset (which is a power of two). Thus all edges within the assigned vertices are coprime; prime two is again excluded by independence of $I$. No additional vertex needs a label coprime to either $z$ or $z+1$, since all their neighbors are already labeled.

The remaining even and odd vertices have equal counts. Pair them arbitrarily and use the constraint graph of edges between pairs. Take the ordinary reservoir in the central region of the full interval, for instance offsets between $N/4$ and $3N/4$ (trimmed by two positions). Use odd starts and the exceptional pairs of the reservoir lemma. At three, the odd members of the selected dyadic pairs and the ordinary odd labels are indivisible; at five the ordinary pair labels avoid divisibility. For larger primes the ordinary packets avoid all conflicts with the selected positive-offset pairs and avoid conflicts on ordinary constraint edges. Hence every core edge is labeled coprimely.

The initially reserved pair $z,z+1$ is at the interval boundary. All subsequent dyadic pairs begin at residues two modulo three and three modulo five, with distances between starts at least $120$ and first positive start at least $z+8$. The first intervening block starts at $z+2$; this and all endpoints at omissions are indivisible by three. If there are no exceptional positive-offset pairs, the first ordinary pair is far inside the interval. All intervening blocks are even, of order at least four, and have both endpoints indivisible by three. The last retained block ends at $A$, nonexceptional by uniqueness, and has order at least $K$. The same boundary-edge Hamiltonicity and pair-joining argument therefore yields an even cycle on the complement of all core labels. The even root receives the second label of some omitted pair (possibly the initial pair), and the next consecutive label is unused. Open the cycle at this next label and join to the root. This gives the required pendant path through all $s$ unused labels, without a suffix construction.

The two cases exhaust the starting intervals. Every reservoir parameter, including the maximum constraint degree, number of exceptional pairs and relative candidate length, is bounded solely in terms of $\Delta$. Taking the minimum of the positive reservoir size constants for $0\le d_0\le2\Delta$ and enlarging $C_\Delta$ proves the uniform linear threshold.
\end{proof}

\begin{corollary}[Bounded degeneracy and a small exceptional neighborhood]\label{cor:linear-degenerate-pendant}
Fix $d,B$. Let $H$ be any $d$-degenerate nonempty graph on $M$ vertices, and $v$ a specified vertex. Suppose $\alpha(H)\ge\lceil M/2\rceil$. If $M$ is even, assume either an independent half avoids $v$, or there is an independent half $I$ and vertices $w\notin I$, $u\in I$ satisfying
\[
 N_H(w)\cap I\subseteq\{u\},\qquad
 |(N_H(w)\cup N_H(u))\setminus(I\cup\{w\})|\le B .
\]
Then for every positive even $s\ge C_{d,B}M$, $H_v(s)$ is uniformly prime, with a constant depending only on $d,B$. In particular no bound on the degrees of the other vertices is imposed.
\end{corollary}
\begin{proof}
The proof of Theorem~\ref{thm:linear-bounded-degree-pendant} applies using the degeneracy form of Lemma~\ref{lem:bounded-degree-packet-reservoir}. To see the uniform constraint on the packet graph, any subset of $l$ pairs covers at most $2l$ core vertices. A $d$-degenerate graph induces at most $2dl$ edges on these vertices, so the associated simple constraint graph on the pairs has at most $2dl+1$ edges, including the possible extra edge to the auxiliary pair. Every induced subgraph of the constraint graph has average degree at most $4d+2$, hence its degeneracy is at most $4d+2$. This holds also after removal of the special assigned vertices. In the exceptional forced-even-root case, the displayed neighborhood hypothesis supplies the assignment of $z,z+1$ and at most $B$ marked odd vertices, exactly as in the earlier proof. The reservoir simultaneously avoids all their positive-offset pair labels, irrespective of how many ordinary vertices are adjacent to them. Thus its constants depend only on $d,B$. All other steps depend only on the interval sizes and parities, not on core degrees, proving the assertion.
\end{proof}

\begin{corollary}[A dominant terminal path in a cactus of growing order]\label{cor:linear-growing-cactus}
Fix $\Delta$. For every connected cactus $H$ of order $M$ and maximum degree at most $\Delta$, every specified vertex $v$, and every positive length $t\ge C'_\Delta(M+1)$ of either parity, the graph $G=H_v(t)$ is uniformly prime if and only if
\[
 \alpha(G)\ge\left\lceil |V(G)|/2\right\rceil .
\]
In particular neither the core order nor its number of cycles needs to be bounded, as long as the attached terminal path dominates the core order by a sufficiently large constant factor.
\end{corollary}
\begin{proof}
Take the short initial path of length $i=1$ or $2$ of the same parity as $t$, forming a cactus $S=H_v(i)$ with a leaf $u$ at its end. Its maximum degree is at most $\Delta+1$ (or two if this is larger). The target is $S_u(t-i)$ with an even increment. The independence identity (Proposition~\ref{prop:selected-arms-independence}) gives
$\alpha(G)=\alpha(S)+(t-i)/2$. Thus independence admissibility of $G$ is precisely that of $S$. At even order of $S$ the additional condition of Theorem~\ref{thm:linear-bounded-degree-pendant} holds by Corollary~\ref{cor:cactus-exterior-automatic}, since $S$ has a leaf. Apply that theorem, using $t-i\ge C_{\max\{2,\Delta+1\}}(M+i)$ after enlarging $C'_\Delta$. Necessity is universal.
\end{proof}

This gives a growing-cycle classification in the dominant-terminal regime for bounded-degree cacti, including the case of a single leaf and arbitrary rooted block branching. It does not bound the orders of admissible counterexamples with all terminal paths short relative to the core, and therefore does not settle the bounded-number-of-leaves, bounded-maximum-degree question without the terminal-length hypothesis.

\begin{corollary}[Simultaneous linear selected-root thresholds]\label{cor:linear-selected-growing}
Fix $\Delta$ and a positive integer $q$. In Theorem~\ref{thm:eventual-selected-attachments}, suppose the order $m=|V(H)|$ may grow and $\Delta(H)\le\Delta$. The same necessary and sufficient conditions hold whenever all $q$ terminal lengths satisfy
\[
 t_i\ge C_{\Delta,q}(m+1)
\]
for a constant depending only on $\Delta,q$. There is no restriction on their ratios or parities, or on coincidences among the specified roots. If $H$ is a cactus, the criterion reduces to the independence inequality of the resulting graph.
\end{corollary}
\begin{proof}
Use the parity-matched stubs and leaves $u_i$ of Theorem~\ref{thm:eventual-selected-attachments}, forming its graph $K$ of order $M\le m+2q$ and maximum degree at most $\max\{2,\Delta+q\}$. The conditions of that theorem are necessary for every choice of lengths. Under those conditions choose a leaf $u_i$ omitted by an independent half if this is possible at even order, and any $u_i$ otherwise. The alternative at even order then gives exactly the hypothesis of Theorem~\ref{thm:linear-bounded-degree-pendant}; at odd order there is no extra condition. Lengthen this stub by an even number $b$ chosen with
\[
 C_{\max\{2,\Delta+q\}}M\le b<C_{\max\{2,\Delta+q\}}M+2 .
\]
The resulting seed is uniformly prime and has order $M+b=O_{\Delta,q}(m+1)$. All remaining increments are even and are based at distinct current leaves, including the new leaf of this lengthened stub. For $C_{\Delta,q}$ sufficiently large the increments each exceed $A_q(M+b+1)$, where $A_q$ is from Theorem~\ref{thm:multi-path-all-lengths}. Apply that theorem with no odd-accessibility condition. In a cactus the stub graph itself has leaves, so its second condition at even order follows from Corollary~\ref{cor:cactus-exterior-automatic}, and the first condition is the independence criterion of the target by the even-extension identity.
\end{proof}

\begin{theorem}[Linear selected-path thresholds for bipartite cores of bounded degeneracy]\label{thm:linear-degenerate-bipartite-paths}
Fix a nonnegative integer $d$ and a positive integer $q$. There exists a constant $C_{d,q}$ with the following property. Let $H$ be any nonempty bipartite $d$-degenerate graph of order $m$, and specify vertices $v_1,\ldots,v_q$, not necessarily distinct. Attach disjoint pendant paths of arbitrary positive lengths $t_1,\ldots,t_q$ at these vertices. If
\[
 \min_i t_i\ge C_{d,q}(m+1),
\]
then the resulting graph is uniformly prime. There is no restriction on the maximum degree of $H$, the parities of the lengths, or their ratios.
\end{theorem}
\begin{proof}
First observe that every bipartite graph $F$ of order $M$ has an independent set of size at least $\lceil M/2\rceil$. Moreover, when $M$ is even, any specified vertex $u$ can be avoided by some independent set of size $M/2$. Indeed, if the bipartition is balanced, use the class not containing $u$; if it is unbalanced, delete $u$ if necessary from the larger class, which still has at least $M/2$ vertices.

For each $i$, attach first a stub of length $e_i=1$ when $t_i$ is odd, and $e_i=2$ when $t_i$ is even. Denote the resulting graph by $K$ and its distinct new leaves by $u_i$. It is bipartite, has order $M=m+\sum_i e_i\le m+2q$, and has degeneracy at most $d'=\max\{1,d\}$: successively deleting the stub vertices leaves $H$. This argument also covers isolated vertices and repeated attachment roots. By the observation about independent sets, $K$ and any one of its new leaves satisfy the first alternative of Corollary~\ref{cor:linear-degenerate-pendant}, whenever that alternative is required.

Let $B=C_{d',0}$ be a sufficient constant in that corollary, increased to at least one. Choose an even integer $b$ with $BM\le b<BM+2$. Extending the stub at $u_1$ by $b$ vertices yields a uniformly prime seed $K'$ of order $M'=M+b$; this step imposes no restriction on the degrees of the vertices of $K$. The distinct current leaves at the $q$ stubs are now the roots of the remaining extensions, of lengths $t_1-e_1-b$ and $t_i-e_i$ for $i>1$. All these differences are even. Choose $C_{d,q}$ large enough that each is at least $A_q(M'+1)$, with $A_q$ from Theorem~\ref{thm:multi-path-all-lengths}, increased to at least one. This is possible since $q$ is fixed and $M'+1\le(1+B)(m+2q)+3$. In particular the differences are positive and the first extension does not overshoot its designated length. Apply that theorem to $K'$ with the empty odd-accessible set. It gives the desired graph, without a comparability hypothesis. The constants depend only on $d,q$.
\end{proof}

\begin{corollary}[Linear terminal extensions preserving the tree homeomorphism type]\label{cor:linear-tree-terminal-homeomorphism}
There is an absolute constant $C$ such that for every tree $T$ of order $m\ge2$, every specified leaf $v$, and every integer $N\ge Cm$, lengthening the terminal path at $v$ by $N-m$ edges produces a uniformly prime tree of order $N$. This extension contains $T$ inducedly and preserves the number of leaves, maximum degree (for $m\ge3$), and the tree obtained by suppressing degree-two vertices. More generally the same linear threshold, with a constant depending only on $q$, applies to independently lengthening any fixed number $q$ of distinct terminal paths by arbitrary lengths, each at least a sufficiently large constant times $m$.
\end{corollary}
\begin{proof}
Trees are bipartite and $1$-degenerate. For $q=1$, apply Theorem~\ref{thm:linear-degenerate-bipartite-paths} with $t_1=N-m$, taking $C$ sufficiently large that $N-m\ge C_{1,1}(m+1)>0$. The old terminal leaf becomes a degree-two vertex and a new leaf appears at the end of the added path. The extension creates no other changes to the degrees of the old vertices, and hence preserves the maximum degree when $m\ge3$; the order-two case is excluded from this degree assertion. Suppressing vertices of degree two gives the same tree. The result for several terminal paths follows by taking their distinct leaf endpoints as the specified roots.
\end{proof}

The last result supplies linear-order induced tree extensions using only terminal lengthening, even for cores with unbounded degree and unbounded numbers of leaves. Equivalently, a tree of arbitrary branching is uniformly prime whenever it has a terminal leg sufficiently long relative to the order of the tree obtained by removing that leg beyond its root. This is a dominant-terminal condition, not a sufficient bound for diameter alone: a long diametral path need not contain a long terminal leg. The ordinary prime-labeling theorem of Haxell, Pikhurko and Taraz~\cite{uni:Haxell} concerns the initial interval and small separators; the present assertion concerns all intervals and a prescribed terminal extension, without a separator condition on the bipartite core.

\begin{corollary}[Linear terminal length for arbitrarily branched triangular expansions]\label{cor:linear-triangulated-trees}
Let $T$ be any tree with $j\ge1$ edges, with any specified root. Form a cactus by completing each edge to a triangle with one new degree-two vertex and adjoining a terminal path of length $t$ at the root. For an absolute constant $C$, whenever $t\ge C(j+1)$ this graph is uniformly prime if and only if $t$ is odd. The degree of the original tree and its number of branches are unrestricted.
\end{corollary}
\begin{proof}
The triangular expansion $H$ of $T$ has order $2j+1$ and independence number $j$: its $j$ added vertices form an independent set, and one initial triangle together with the two new vertices of each subsequent triangle gives disjoint sets each contributing at most one. For even $t$, the at most $t/2$ independently selectable path vertices cannot raise the total to $\lceil(2j+1+t)/2\rceil$. For odd $t$, let $S$ be $H$ with the first pendant edge adjoined and new leaf $v$. The added triangle vertices and $v$ form an independent half $I$ of $S$. Let $w$ be an original leaf of $T$ different from the specified root, and $u$ the added vertex of its incident triangle. The only neighbor of $w$ in $I$ is $u$, and its original tree neighbor is the only vertex in $(N_S(w)\cup N_S(u))\setminus(I\cup\{w\})$. Since $S$ is a cactus, it is $2$-degenerate: every nonempty subgraph has an isolated vertex, a leaf, or a degree-two vertex of an end cycle block. Corollary~\ref{cor:linear-degenerate-pendant} therefore applies with $d=2,B=1$ to $S$, at $v$, for an even increment $s=t-1$ at least $C_{2,1}(2j+2)$. Enlarge the absolute constant $C$. This yields the result, which contains the triangle-bouquet linear bound as a special case.
\end{proof}

\section{Rooted odd-cycle cacti and triangular-chain classifications}\label{nav:sec:rooted-triangular-cacti}

Xue, Liu and Liu~\cite{XueLiuLiu2024} established the general lower bound $\alpha(G)\ge\lceil |V(G)|/3\rceil$ for cactus graphs and studied extremal spectral radius at a fixed independence number. For uniform primality the relevant threshold is half the order. We record a structural reduction for a different regime, where a single short pendant edge is present and all remaining blocks are odd cycles. This can produce graphs of arbitrarily large order without any long degree-two chains or large maximum degree.

\begin{theorem}[Odd-cycle block criterion at independence equality]\label{thm:odd-block-independence}
Let $G$ consist of a connected cactus $H$ all of whose blocks are odd cycles, and one new leaf at a specified vertex $v$ of $H$. The trivial one-vertex $H$ is also allowed. Root the block structure of $H$ at $v$. For each cycle block $B$ of length $2k+1$, let its parent vertex be the unique vertex of $B$ through which its block is reached from $v$ (or $v$ itself for blocks incident with $v$). List the other vertices in path order as $1,2,\ldots,2k$. Mark the positions of vertices from which further blocks descend. The following conditions are equivalent:
\begin{enumerate}
\item $\alpha(G)\ge |V(G)|/2$;
\item in every block there is an integer $r\in[0,k]$ such that every marked even position $2i$ satisfies $i\le r$ and every marked odd position $2i-1$ satisfies $i>r$.
\end{enumerate}
Equivalently, within the path order of each block all its marked even positions precede all its marked odd positions, with either class possibly empty. In the admissible case $\alpha(G)=|V(G)|/2$.
\end{theorem}
\begin{proof}
The rooted block structure partitions the vertices other than $v$ and the new leaf into the $2k$ new vertices of each block. The block-cut tree ensures these sets are disjoint. At most $k$ vertices of each such path belong to an independent set, and at most one of $v$ and the new leaf belongs to it. Consequently
\[
 |V(G)|=2+2\sum_B k_B,\qquad
 \alpha(G)\le1+\sum_B k_B=|V(G)|/2 .
\]
A maximum independent set may always be chosen containing the leaf (replace its neighbor if necessary). Under equality it omits $v$ and takes exactly $k_B$ new vertices in every block. If a parent vertex of some block were selected, both ends of its $2k$-vertex new path would be forbidden, leaving a path on $2k-2$ vertices with independence number $k-1$. Hence no vertex with a descending block can be selected. In particular all marked vertices must be avoided.

The independent sets of size $k$ in a path on $2k$ vertices are exactly
\[
 \{1,3,\ldots,2r-1\}\ \cup\ \{2r+2,2r+4,\ldots,2k\},
 \qquad 0\le r\le k .
\]
Indeed the $k$ selected vertices have at least $k-1$ unselected vertices between successive selections, leaving exactly one extra gap unit among the two end gaps and the $k-1$ internal gaps. Its position gives precisely this list. Avoiding all marked positions in such a set is exactly condition 2. This proves necessity. Conversely choose a listed set satisfying the local condition in every block. No chosen vertex is a parent of a descending block, and the root $v$ is omitted, so the union is independent across all blocks. Adjoin the external leaf to obtain an independent set of size $1+\sum_B k_B$. This proves sufficiency and the equality. The equivalent ordering condition follows by taking the largest required lower bound and the smallest required upper bound on $r$; reversing the direction of the path interchanges the parities and reverses the order, so the condition is independent of that choice.
\end{proof}

\begin{corollary}[A complete short-tail classification at maximum degree four]\label{cor:triangular-cactus-degree-four}
With $G,H,v$ as above, suppose every block of $H$ is a triangle. Then $G$ is independence-admissible if and only if it is obtained from a rooted tree $T$ by adding one degree-two vertex adjacent to both ends of each edge of $T$, retaining the original edge, and adding one leaf at the root of $T$. In this class, if $\Delta(G)\le4$, uniform primality is equivalent to independence admissibility, for every order, with no bound on the number of triangles.
\end{corollary}
\begin{proof}
The block criterion for $k=1$ says that in each triangle at least one of its two new vertices has no further blocks descending from it. Choose such a vertex in each triangle as its added degree-two vertex. The other new vertex and the parent form an edge in a rooted tree, because every new nonchosen vertex is joined to its unique earlier parent and there are no additional edges between blocks. This gives exactly the stated construction. Conversely, root such a tree at its specified vertex: in every triangle the added degree-two vertex has no descending block, so the block criterion applies.

For vertices of the underlying tree the degree in $G$ is twice the tree degree, plus one at the root. Thus $\Delta(G)\le4$ forces every tree degree at most two and the root degree at most one. The tree is a path rooted at an end (including the trivial tree). Its triangular expansion is a chain of triangles meeting at successive cut vertices, with an external leaf at one end. This graph has a labeling on every even-start interval by assigning the leaf its first, even label and then assigning the successive spine vertices the odd labels in increasing order; the even integers between consecutive spine labels go to the additional degree-two vertices. Each triangle has three consecutive labels beginning with an odd integer. Every edge is coprime. On an odd-start interval of the same even order use the signed reflection of the even-start construction. Necessity is the independence obstruction.
\end{proof}

The last result covers a class in which every cycle can have length three, the unique terminal path has length one, and both the maximum degree and the leaf count are bounded. It gives exact classifications there rather than an asymptotic tail-extension theorem. For more general odd-cycle blocks the local independence test isolates the admissible shapes.

\subsection{Two-track terminal templates for triangular chains}\label{subsec:triangular-chain-states}

We next remove the terminal-length assumption for the triangular expansion of a path with a specified attachment vertex. The difficulty for an interior root is that the two chains cannot both be extended consecutively outwards from opposite ends of an even interval. Instead we keep two odd terminals simultaneously near the upper end of an interval, and extend both chains through a fixed-size block of twelve more labels. This produces an exact classification (with small finite arithmetic certificates), not an asymptotic threshold.

Let $C(r,s;t)$ denote the graph obtained from a path of $r+s$ edges by completing each edge to a triangle with one new degree-two vertex, and attaching a path of length $t$ to the original vertex at distances $r$ and $s$ from the ends. Thus the two triangular arms have $r$ and $s$ triangles, share only the root, and there is a plain terminal path of length $t$. We allow $r,s\ge0$, $r+s\ge1$, and $t\ge1$. Its order is $2(r+s)+t+1$.

\begin{lemma}[A two-track extension by twelve labels]\label{lem:two-track-triangle-extension}
Let $b$ be any even integer with $b\equiv1\pmod3$. Suppose two triangular chains have current odd terminal labels $b-3$ and $b-1$, respectively, and all labels in $[b,b+11]$ are unused. For any one of
\[
 (p,q)=(2,4),\quad(3,3),\quad(4,2),
\]
one can append $p$ triangles to the first chain and $q$ triangles to the second, using all twelve new labels, with respective new odd terminals $b+9,b+11$. All edges of the added triangles join coprime labels. Moreover the offset templates for this construction have edge differences supported on primes at most $13$.
\end{lemma}
\begin{proof}
Use the finite certificate \texttt{two\_track\_triangle\_templates.json}. Use odd terminal offsets $-3,-1$ for the two old vertices, and new odd offsets $1,3,5,7,9,11$. Each row consists of an ordered permutation $(o_1,\ldots,o_6)$ of these odd offsets and an ordered permutation $(e_1,\ldots,e_6)$ of $0,2,4,6,8,10$. Break the list of odd offsets after position $p$. The first arm starts from $-3$ and follows $o_1,\ldots,o_p$; the second starts from $-1$ and follows $o_{p+1},\ldots,o_6$. For each step use $e_i$ as its added third vertex, joined to both odd endpoints. The required new terminal offsets are $o_p=9$ and $o_6=11$.

For a residue $b$ modulo
\[
 P=2\cdot3\cdot5\cdot7\cdot11\cdot13=30030
\]
the validity of a template is tested by $\gcd(b+i,|j-i|)=1$ on its specified offset edges. Every difference is at most fourteen, hence has prime support in $P$. There are exactly $5005$ residues $b\equiv4\pmod6$ modulo $P$. The supplied certificates cover every one of these residues for each requested pair, with the following numbers of templates:
\[
\begin{array}{c|r|r}
 (p,q)&\text{templates}&\text{covered residues}\\\hline
 (2,4)&7&5005\\
 (3,3)&15&5005\\
 (4,2)&18&5005
\end{array}
\]
The independent verification program \texttt{verify\_two\_track\_triangles.py} checks the offset permutations, both terminal constraints, the bounded prime support, every edge condition, and the union of residue masks. Periodicity makes the finite check valid for every integer $b$ of the prescribed class, including signed intervals. The construction consumes exactly the new labels of the interval. At the next stage $b'=b+12$ is still even and congruent to one modulo three, and the two terminals are again $b'-3,b'-1$.
\end{proof}

\begin{lemma}[Initial and short-arm templates]\label{lem:two-track-triangle-seeds}
For the graphs $C(r,s;t)$ with $t=1$ or $3$ the following finite templates exist on every even-start interval of their order, under the stated congruences. All edge differences have prime support in $P=30030$.

\begin{enumerate}
\item For $1\le r\le7$ and $s=1$, the terminal of the second triangular arm can be assigned the largest label, which is odd. There is no further restriction on the even start. For $t=3$ the plain path's leaf can additionally be assigned the smallest label.
\item For the $(t,r_0,s_0)$ profiles in the following table, when the even start $a$ has the specified residue modulo three, the two triangular arm terminals can be assigned the second-largest odd label and the largest odd label, respectively. Again, when $t=3$ the plain path's leaf is at the smallest label. In all rows the label $b=a+2(r_0+s_0)+t+1$ immediately above the interval is even and congruent to one modulo three.
\[
\begin{array}{c|c|cc|r}
 t&a\bmod3&r_0&s_0&\text{templates}\\\hline
 1&0&2&2&3\\
 1&1&1&1&2\\
 1&2&2&1&1\\\hline
 3&0&5&1&16\\
 3&1&2&2&7\\
 3&2&1&1&2
\end{array}
\]
\end{enumerate}
\end{lemma}
\begin{proof}
Use the initial and short-arm certificates in the same template file as in Lemma~\ref{lem:two-track-triangle-extension}. For specificity, the vertex order of the odd-offset list in each seed template is the root, the successive original path vertices of arm one, the successive original path vertices of arm two, and (if $t=3$) the second vertex on the plain path measured from the root. The even-offset list gives the third vertices of the successive triangles in arm one and then arm two; the last even entry is the plain leaf for $t=1$. For $t=3$ the last two even entries are the first plain-path vertex and the final leaf. The checker requires each list to be the full appropriate parity class in the offset interval. It constructs the triangle and plain-path edges directly in this order.

For every profile, each template has prime support among the primes at most thirteen; no difference with a larger prime factor is permitted. If $P_0$ is the product of the prescribed support primes for that profile (a divisor of $P$), the code checks coverage of every even residue of $a$ modulo $P_0$ and, for the initial templates, within the required modulo-three class. In part 1 the first seven values of $r$, respectively, have the following numbers of templates:
\[
\begin{array}{c|rrrrrrr}
 r&1&2&3&4&5&6&7\\\hline
 t=1&2&6&4&12&23&43&62\\
 t=3&5&8&9&24&43&59&101
\end{array}
\]
The checker verifies that the second terminal is at offset $2(r+1)+t$ (the largest offset). For the initial templates it checks the additional first terminal two less than that, and for $t=3$ it checks that the last even entry is zero. The congruence assertion about $b$ follows by substituting the rows in the initial table. Each edge is checked by its gcd residue condition; the union of its template masks equals the entire prescribed class. Thus all assertions of the lemma are consequences of the finite certificates, with no sampling of unbounded starts.
\end{proof}

\begin{theorem}[Complete triangular-chain classification with an arbitrary terminal path]\label{thm:all-triangular-chain-tail}
For all $r,s\ge0$, $r+s\ge1$, and $t\ge1$,
\[
 C(r,s;t)\text{ is uniformly prime}\quad\Longleftrightarrow\quad t\text{ is odd}.
\]
No bound on the lengths or their ratios is required. In all positive cases,
\[
 \tau(C(r,s;t))\le 30030 .
\]
\end{theorem}
\begin{proof}
The triangular expansion of the underlying path alone has independence number $r+s$, by the partition into one initial triangle and the pairs of new vertices of the remaining triangles. If $t$ is even, the appended path contributes at most $t/2$ selected vertices, fewer in total than the ceiling of half the order. Thus uniform primality fails.

Suppose $t$ is odd, so the full graph order is even; use signed reflection to take an even start. If one arm is empty, label from the plain leaf consecutively towards the root and then along the odd spine, with the even label between two successive odds assigned to their third triangle vertex. This works for every even start since the root is odd. Assume both arms are positive, and interchange them if needed to have $1\le r\le s$.

It suffices first to prove the cases $t=1,3$, requiring the plain leaf at the lower endpoint when $t=3$. Higher odd $t$ will then be obtained by putting $C(r,s;3)$ on the final interval of the required size and adjoining the preceding $t-3$ labels consecutively outwards from its prescribed leaf.

For $r\le7$, use part 1 of Lemma~\ref{lem:two-track-triangle-seeds} for the seed $C(r,1;t)$. Its second arm terminal is the largest odd label of its interval. Append $s-1$ triangles consecutively: each next pair of labels consists of the next even integer and the following odd integer. The three labels of each new triangle are therefore consecutive beginning with an odd integer. The first arm and the plain path are unchanged.

For $r\ge8$, start with the appropriate two-terminal seed $C(r_0,s_0;t)$ from part 2 of the same lemma, taking the first arm to be the one whose final length will be $r$. Let $b$ be the next unused label. The two terminals satisfy the hypothesis of Lemma~\ref{lem:two-track-triangle-extension}. In all rows except $(t,a\bmod3)=(3,0)$, we have $r_0\le2$ and $s_0\le r_0$. Write
\[
 r-r_0=3h+e,\qquad 0\le e\le2 .
\]
Here $h\ge2$ so $h\ge e$. Apply $e$ blocks of type $(4,2)$ and $h-e$ blocks of type $(3,3)$. The new first arm has length $r_0+3h+e=r$; the second has length $s_0+3h-e\le r\le s$. Each step preserves the prescribed positions of the two terminals and the congruence condition at the upper boundary, so the blocks can be used successively.

In the exceptional seed row $(t,a\bmod3)=(3,0)$ take $(r_0,s_0)=(5,1)$. For $r\ge11$ the same argument applies since $r-r_0\ge6$. For $r=8$ use one $(3,3)$ block, for $r=9$ one $(4,2)$ block, and for $r=10$ one $(2,4)$ and one $(3,3)$ block. The second arm lengths are respectively $4,3,8$, each no greater than $r$. This exhausts the large-shorter-arm range.

At the end of these two-track extensions the second terminal is the largest odd label. Append its remaining triangles consecutively to reach length $s$. Each block adds exactly two labels per new triangle, with no reuse of the old terminal labels except at the required attachment vertices. Hence the construction uses precisely the entire interval of the graph's order. The plain leaf is unchanged during the extensions, and it is at the initial even label when $t=3$. As explained above, for any larger odd $t$ lengthen it by $t-3$ consecutive labels preceding the whole construction. Undo signed reflection if necessary.

Every template used in a seed or two-track block has edge differences supported on primes at most thirteen, while the straight extensions use only differences one and two. After fixing one labeling for each residue class modulo $P=30030$ of the complete interval's start (including the choice of reflection), the same offset template works for every start in that class. This gives the asserted uniform bound on template complexity, even as all three lengths grow.
\end{proof}

\begin{corollary}[One terminal path and triangular blocks at maximum degree five]\label{cor:triangular-cactus-degree-five}
Let $H$ be a connected cactus all of whose blocks are triangles, or the one-vertex graph, and attach a single positive-length path at any vertex of $H$, forming $G$. If $\Delta(G)\le5$, then
\[
 G\text{ is uniformly prime}\quad\Longleftrightarrow\quad
 \alpha(G)\ge\left\lceil|V(G)|/2\right\rceil .
\]
There is no restriction on the number of cycles or the terminal length.
\end{corollary}
\begin{proof}
The trivial core gives a path. For later use, we record the following reduction without imposing any degree bound on the core. If the core has $j\ge1$ triangles, its independence number is at most $j$, by the same initial-triangle and new-pair partition. Thus an even terminal length fails the independence criterion. For an odd terminal length $t$, reduce it to one edge. The order and independence number fall by $t-1$ and $(t-1)/2$, respectively, by the even-path identity. The reduced graph remains admissible exactly when the original is. By Corollary~\ref{cor:triangular-cactus-degree-four} (its structural part, without the degree bound), an admissible reduced graph is the triangular expansion of a rooted tree plus a single leaf. In the core, original tree degrees are doubled and the added triangle vertices have degree two; the root has one additional incident edge in the full graph. This admissible-core reduction does not require the maximum-degree-five assumption. The maximum-degree-five assumption forces the tree to be a path, now rooted at an arbitrary vertex, not necessarily at an end. The original graph is therefore $C(r,s;t)$ for some $r,s$, with $t$ odd. Theorem~\ref{thm:all-triangular-chain-tail} proves sufficiency. Necessity is universal.
\end{proof}

\begin{theorem}[Template complexity of triangular chains]\label{thm:triangle-chain-template-bounds}
For every odd $t\ge1$ and $r,s\ge0$ with $r+s\ge1$, one has
\[
 \tau(C(r,s;t))=
 \begin{cases}
 2,&\min(r,s)=0,\\
 4,&\min(r,s)=1,
 \end{cases}
\]
and for $r,s\ge2$,
\[
 4\le\tau(C(r,s;t))\le30030 .
\]
\end{theorem}
\begin{proof}
The end-rooted construction of Theorem~\ref{thm:all-triangular-chain-tail} gives two parity templates, and a graph with a triangle cannot have template complexity one.

Consider an interior root. Put $k=r+s$. The triangular core has independence number $k$, and the plain path adds at most $(t+1)/2$ independently selectable vertices. At equality, if the root were selected then the first plain-path vertex would be excluded, reducing the possible contribution of the plain path to $(t-1)/2$. Hence every independent half omits the root and selects exactly $(t+1)/2$ of the plain-path vertices, necessarily at distances $1,3,\ldots,t$ from it. Root the triangular blocks at the specified interior vertex. As in Theorem~\ref{thm:odd-block-independence}, the two new vertices of each triangle can contribute at most one, and all $k$ contributions must be attained. In particular an even-label independent half contains one neighbor in each of the two root triangles, and contains the first plain-path vertex. These are three distinct neighbors of the odd-labeled root.

In a parity template, any edge incident with an even label must have difference one (Lemma~\ref{lem:parity-difference}). The odd root cannot have three such neighbors, since only its two consecutive numerical labels are possible. Therefore no template valid for an entire starting parity exists for this graph. Every offset template of a nonbipartite graph that is valid for any start must be confined to a single starting parity: on a triangle at least one edge has even offset difference, forcing its two labels to be odd. Without a template covering a whole parity, at least two are needed for each parity, proving the lower bound four. The upper bound is Theorem~\ref{thm:all-triangular-chain-tail}.

For $r=1$ and $s\ge1$, the following two explicit templates cover even starts for the single-edge plain tail. First label the plain leaf $a$, the sole odd vertex on the short arm $a+1$, and the root $a+3$; put the remaining odd spine labels $a+5,a+7,\ldots$ in increasing order along the long arm and put every even interstitial label on the triangle between its odd neighbors. This works if $3\nmid a$. The second template swaps the labels $a+1,a+3$ of the short-arm end and the root, keeping everything else. The leaf edge is then consecutive, the short triangle still has three consecutive labels starting odd, and its neighboring triangle on the long arm has labels $a+1,a+4,a+5$; its only possible odd prime conflict is three, avoided whenever $3\nmid a+1$. One of the two conditions holds for every $a$. Both templates label the leaf at the lower numerical endpoint. Consequently for arbitrary odd $t$ use them on the interval starting at $a+t-1$ and prepend the remaining $t-1$ consecutive labels to the plain path. Reflect the resulting two templates to cover all odd starts. This gives at most four templates; the lower bound is already proved.
\end{proof}

The two-track construction handles arbitrarily long interior-root chains, including those with a single short leaf edge; it is independent of the growing-core tail thresholds. Its restricted prime support also distinguishes these cacti from the high-degree bouquet counterexamples. No such conclusion is yet asserted for an arbitrary branching tree expanded into triangles with a short tail, or for cacti with other cycle or bridge-block structures.

\section{One degree-three branch: seeds and frontier constructions}\label{nav:sec:single-branch-triangular}

For a nontrivial tree $T$, denote its triangular expansion, with a plain path of length $t\ge1$ adjoined at an original vertex $w$, by $H(T,w;t)$. The original edges of $T$ remain, and each receives one new vertex completing a triangle. As in Corollary~\ref{cor:linear-triangulated-trees}, if $k=|E(T)|$, the triangular core has independence number $k$. The order of $H(T,w;t)$ is $2k+t+1$; the independence criterion is equivalent to $t$ odd, since for odd $t$ one can take all $k$ added triangle vertices and the alternating vertices of the terminal path.

\begin{lemma}[A one-terminal extension for a triangular caterpillar]\label{lem:triangular-comb-tiles}
Suppose the current terminal has odd label $b-1$, where $b$ is even, and all labels from $b$ onwards are unused. A binary word of spine steps specifies a new spine edge at each step, with an additional single side edge at its new endpoint when the bit is one. Expand all these edges into triangles. Each of the following words can be appended using precisely the next $2m$ labels, where $m$ is the number of new triangles, with its final spine vertex labeled $b+2m-1$:
\[
 0\quad\text{(all $b$)},\qquad
 1\quad (3\nmid b),\qquad
 11\quad (3\mid b),\qquad
 10\quad\text{(all $b$)}.
\]
All edge differences are supported on the primes $2,3$.
\end{lemma}
\begin{proof}
List original tree vertices in the order old terminal, new spine vertex at the first step, its side vertex if present, new spine vertex at the second step, and its side vertex if present. List triangle third vertices in the order of their corresponding tree edges, taking the spine edge first and then its side edge at each step. The following lists are offsets from $b$ in these two orders:
\[
\begin{array}{c|c|l|l}
 \text{word}&\text{condition}&\text{original vertices}&\text{third vertices}\\\hline
 0&\text{all}&-1,1&0\\
 1&b\not\equiv0\pmod3&-1,3,1&0,2\\
 11&b\equiv0\pmod3&-1,1,3,7,5&0,2,4,6\\
 10&b\not\equiv2\pmod3&-1,1,3,5&0,2,4\\
 10&b\equiv2\pmod3&-1,3,1,5&2,0,4
\end{array}
\]
Each original vertex has an odd label, each third vertex an even label, and the new offsets partition $[0,2m-1]$. Edges with differences $1,2,4$ or $8$ are automatically coprime. For word $1$ the only other edge has offsets $(0,3)$; for $11$ the only other edges are among $1,4,7$, whose labels are nonzero modulo three. For the first $10$ row the other edge has offsets $(1,4)$; for the second $10$ row they are $(-1,2)$ and $(0,3)$. All these differences are three or six, and the displayed conditions exclude the relevant divisibility. In each row the final spine vertex has the largest new offset. This proves all assertions.
\end{proof}

\begin{theorem}[Triangular expansions of spine-end caterpillars]\label{thm:triangular-spine-caterpillars}
Let $T$ consist of a spine $v_0,v_1,\ldots,v_L$, $L\ge1$, and at most one additional leaf at each interior vertex $v_i$, $1\le i<L$. There are no additional leaves at the spine ends. Then $H(T,v_0;t)$ is uniformly prime exactly when $t$ is odd. In those cases its template complexity is at most six, independently of the number or arrangement of branching vertices.
\end{theorem}
\begin{proof}
Necessity follows from the independence criterion above. For odd $t$ and an even start $a$, assign the terminal path and $v_0$ the consecutive labels from $a$ at the plain leaf to $a+t$ at $v_0$. The latter is odd. The remaining spine steps are a binary word ending in zero, with bit one exactly when the new vertex has an additional leaf. Start at $b=a+t+1$ and read this word from left to right. If the next bit is zero, apply the $0$ row of Lemma~\ref{lem:triangular-comb-tiles}. If it is one and $3\nmid b$, apply the $1$ row. Otherwise another bit exists, since the word ends in zero. If the next two bits are $11$, apply the $11$ row; if they are $10$, apply the $10$ row. Delete the consumed bits and advance $b$ by twice their number of triangles. The hypotheses of the extension lemma are preserved, and the process terminates after consuming the entire word. This labels the whole graph on precisely its required interval. Signed reflection gives odd starts. For each even residue class modulo six the same row choices give the same offsets throughout, and reflection supplies three further templates, proving the bound.
\end{proof}

\begin{proposition}[Branching requires more than parity templates]\label{prop:triangular-branch-template-lower}
Let $t$ be odd. If $H(T,w;t)$ is uniformly prime, and either $T$ has a vertex of degree at least three or $\deg_T(w)\ge2$, then
\[
 \tau(H(T,w;t))\ge4.
\]
In particular the branching caterpillar family of Theorem~\ref{thm:triangular-spine-caterpillars} has $4\le\tau\le6$.
\end{proposition}
\begin{proof}
In an independent half of the graph, $w$ cannot be selected: selection of $w$ reduces the contribution from the terminal path to at most $(t-1)/2$, while the whole triangular core contributes at most $k$. Thus the terminal path contributes exactly $(t+1)/2$ vertices, necessarily including its first vertex. Orient $T$ away from $w$ and partition the triangular core other than $w$ into the pairs consisting of each nonroot original vertex and the third vertex of its parent-edge triangle. Each pair contributes exactly one vertex to the independent half. An original vertex having a child cannot belong to this independent half, since both vertices in its child's pair would then be excluded. In a prime labeling of an even-order interval the even labels form such an independent half. All nonleaf original vertices and $w$ consequently have odd labels. A nonroot vertex of tree degree at least three has an odd-labeled parent and receives an even-labeled neighbor from its parent-edge triangle and from every child-edge triangle, at least three distinct even neighbors. If $w$ has degree at least two, it receives an even neighbor from each child-edge triangle and the first vertex of the terminal path. Thus either hypothesis forces an odd vertex with at least three even neighbors in every admissible parity assignment. A template valid for a whole starting parity would, by Lemma~\ref{lem:parity-difference}, give difference one on all edges incident to even labels, which is impossible at this vertex. Since the graph contains a triangle, every valid template is confined to one starting parity. At least two templates per parity are needed.
\end{proof}

\begin{lemma}[Finite branching seeds and a two-track remainder block]\label{lem:branching-triangle-seeds}
The following finite constructions exist for every even start $a$ in the indicated congruence class, all with edge differences supported on $2,3,5,7,11,13$.
\begin{enumerate}
\item A two-track block as in Lemma~\ref{lem:two-track-triangle-extension}, but with increments $(5,4)$, uses eighteen new labels and preserves both the terminal state and the modulo-three condition.
\item Define three types of seeds. In type $F$ start with an old terminal labeled $a-1$, extend a stem of $d$ triangles, and then split into arms of $r,s$ triangles. In type $R$, use a new root, a stem of one triangle and arms of $r,s$ triangles, with a plain leaf at the root. In type $B$, start at a new root having three arms of $1,r,s$ triangles and a plain leaf. All labels other than the old terminal in type $F$ are drawn bijectively from the next interval starting at $a$. In types $R,B$ the plain leaf can have label $a$.
For $1\le r\le6$, all three types with $s=1$ (and $d=1$ for $F$) have a seed with the second variable-arm terminal at the largest odd label of the interval.
\item The following additional seeds have the first and second variable-arm terminals at the second-largest and largest odd labels, respectively. Their next unused label $b$ is even and $b\equiv1\pmod3$.
\[
\begin{array}{c|c|c|rr|r}
 \text{type}&a\bmod3&d&r&s&\text{templates}\\\hline
 F&0&1&3&1&3\\
 F&1&1&1&1&1\\
 F&0&2&2&1&3\\\hline
 R&0&1&5&1&18\\
 R&1&1&2&2&4\\
 R&2&1&1&1&1\\\hline
 B&0&0&3&3&21\\
 B&1&0&2&2&4\\
 B&2&0&1&1&1
\end{array}
\]
\end{enumerate}
\end{lemma}
\begin{proof}
Use the finite certificate file
\texttt{branching\_triangle\_templates.json} and its independent checker
\texttt{verify\_branching\_triangles.py}. In the two-track block the two old odd offsets are $-3,-1$. The new odd offsets are a permutation of $1,3,\ldots,17$, and the new even offsets a permutation of $0,2,\ldots,16$. Follow the first five odd entries along track one and the next four along track two, with the even entries giving the successive third vertices. The new terminals are at offsets $15,17$. There are fourteen certified templates covering all $5005$ even residues congruent to one modulo three, modulo $30030$.

For each seed, number the original vertices from the root or old terminal, then along the stem (if any), then successively along each arm, in the order given in the statement. The odd list consists of their offsets; the even list consists of the third-vertex offsets, ordered by the corresponding edges, followed by the plain leaf in types $R,B$. The checker constructs the edges from these orders, verifies all offset permutations and prescribed terminal and leaf offsets, and verifies that every edge difference has prime support in the stated set. For each profile it takes the product of the support primes and checks the union of the gcd residue masks of the templates against the full prescribed class of even starts. Because every difference is supported on those primes, this check proves coverage for all integer starts in that class. The numbers of templates for the short-arm seeds, in order $r=1,\ldots,6$, are
\[
\begin{array}{c|rrrrrr}
 F&2&5&8&11&24&22\\
 R&3&6&9&22&42&112\\
 B&3&5&7&29&43&61 .
\end{array}
\]
The nine other profiles have the counts in the statement. The assertion about the next unused label follows by substituting the profile sizes; these are $2(d+r+s)$ new labels for $F$, $2(1+r+s)+2$ for $R$ and $2(1+r+s)+2$ for $B$. All the residue checks use the same coprimality identity as Lemma~\ref{lem:two-track-triangle-seeds}. The certificate of every profile is included.
\end{proof}

\begin{lemma}[Completion from the branching seeds]\label{lem:branching-two-track-completion}
In each of the types $F,R,B$ in Lemma~\ref{lem:branching-triangle-seeds}, let the desired two variable-arm lengths be $r\le s$. A short-arm seed suffices for $r\le6$. For $r\ge7$, any of the corresponding two-terminal seed rows (with the indicated start congruence) can be completed to the desired lengths, with the second terminal at the largest odd label of the completed interval, and with the same prime support.
\end{lemma}
\begin{proof}
For $r\le6$, extend the second arm of the seed consecutively from its largest odd label. For $r\ge7$, write $(r_0,s_0)$ for the seed arm lengths and $L=r-r_0$. The table gives $1\le s_0\le r_0\le5$, and $L\ge2$. If $L=2$, then $r=7$, $r_0=5$, $s_0=1$; use the $(2,4)$ block. If $L=3,4,5$, use respectively $(3,3)$, $(4,2)$ or $(5,4)$. In each case the first arm reaches $r$ and the second has length at most $r$ (for $L=2$ it has length five). For $L\ge6$ write $L=3h+e$ with $0\le e\le2\le h$. Apply $e$ blocks of $(4,2)$ and $h-e$ of $(3,3)$; the total second increment is $3h-e\le L$. These blocks are available by Lemmas~\ref{lem:two-track-triangle-extension} and \ref{lem:branching-triangle-seeds}; they preserve the upper boundary state. After them, extend the second arm consecutively from its largest odd label to length $s$. Each step adds exactly the new unused labels and leaves all other vertices and edges undisturbed.
\end{proof}

\begin{theorem}[Rooted fork extension at an odd maximum label]\label{thm:triangular-rooted-fork-extension}
Suppose a coprime labeling has used a complete interval whose largest label is odd and is assigned to a specified terminal. Attach a stem of $d$ triangles at that terminal and split at its end into two arms of $r,s$ triangles, where $d\ge2$ and $r,s\ge1$. The labeling extends using exactly the next $2(d+r+s)$ labels, with the longer arm terminal at the new maximum. All new edges have differences supported on $2,3,5,7,11,13$. The same holds for $d=1$ if $\min(r,s)\le6$, or if the first unused label is not congruent to two modulo three.
\end{theorem}
\begin{proof}
Interchange the arms to assume $r\le s$. If $r\le6$, first append $d-1$ consecutive triangles, each using the next even and odd label. Use the type $F$ short-arm seed and Lemma~\ref{lem:branching-two-track-completion}. For $r\ge7$, tentatively append $d-1$ consecutive triangles. Let $a$ be the next unused even label. If $a\equiv0,1\pmod3$, use the corresponding stem-one row of type $F$ and the completion lemma. If $a\equiv2\pmod3$ and $d\ge2$, append only $d-2$ consecutive triangles instead. The new first unused label is $a-2\equiv0\pmod3$; use the stem-two row of type $F$, then its completion. The stem length is in every case exactly $d$, and the arm lengths and largest terminal are as desired. The $d=1$ qualifications give precisely the cases in which the same argument is available.
\end{proof}

\begin{theorem}[Single-branch triangular expansions with selected terminal placements]\label{thm:single-branch-selected-roots}
Let $T$ have exactly one vertex $z$ of degree three and no higher-degree vertices, so its three arms from $z$ are paths of arbitrary positive lengths. For each of the following placements of $w$, $H(T,w;t)$ is uniformly prime if and only if $t$ is odd:
\begin{enumerate}
\item $w$ is any leaf of $T$;
\item $w=z$ and at least one of the three arms of $T$ has length one;
\item $w$ is strictly between $z$ and a leaf, at distance $d$ from $z$ and distance $q$ from that leaf, with $d\ge q+2$.
\end{enumerate}
In all positive cases $\tau(H(T,w;t))\le30030$.
\end{theorem}
\begin{proof}
The independence criterion gives necessity. Assume odd $t$ and take an even-start interval; use signed reflection for the other parity.

In case 1, if the distance $d$ from $w$ to $z$ is at least two, label from the plain leaf consecutively to $w$, whose label is odd, and apply Theorem~\ref{thm:triangular-rooted-fork-extension} to the other two arms. For $d=1$ place the graph with a unit plain tail on the final subinterval, starting at $a+t-1$, where $a$ is the start of the full interval. Use the type $R$ seeds and Lemma~\ref{lem:branching-two-track-completion}, after ordering the two arms from $z$ by length. All the type $R$ seeds put the plain leaf at the first label of the subinterval. Extend it using the $t-1$ preceding consecutive labels in reverse order. This supplies the requested terminal length and no other label changes.

For case 2, designate the unit triangular arm and order the other two arms by length. Use type $B$ in exactly the same way on the final subinterval, with its plain leaf at the smallest label, extending that leaf consecutively to obtain the full odd tail.

In case 3 first label $C(q,d-2;t)$ on the initial subinterval. The even-start construction in Theorem~\ref{thm:all-triangular-chain-tail} labels the terminal of its longer triangular arm at the largest odd label; when $d-2=q$ designate the stem direction as its second arm. From that terminal apply the rooted fork extension with a stem of two triangles and the two remaining arms at $z$. The total length of the stem is now $d$, and the whole graph has the required labeling.

The choices in all constructions depend only on lengths and residues modulo $30030$: every new edge has difference supported on its prime factors. Signed reflection does not change absolute edge differences. Fix a template for each start residue of the full interval modulo $30030$, proving the bound.
\end{proof}

\begin{corollary}[Triangular expansions with separated side paths]\label{cor:triangular-separated-side-paths}
Let $T$ consist of a spine $v_0,\ldots,v_L$, $L\ge1$, with side paths of arbitrary positive lengths $r_i$ at distinct interior spine positions $j_1<\cdots<j_h$. The side paths are otherwise disjoint from the spine and each other. If $h\ge1$, suppose
\[
 j_1\ge2,\qquad
 j_{i+1}-j_i\ge r_i+2\ (1\le i<h),\qquad
 L-j_h\ge r_h.
\]
Then $H(T,v_0;t)$ is uniformly prime exactly when $t$ is odd, with $\tau\le30030$ in all positive cases. There is no bound on $h$ or the individual side-path lengths.
\end{corollary}
\begin{proof}
Use the independence criterion for necessity. For odd $t$ and an even start, begin with consecutive labels from the plain leaf to the root $v_0$. At the first branch use Theorem~\ref{thm:triangular-rooted-fork-extension} with stem length $j_1$, side length $r_1$, and continuation length $r_1$ along the spine, designating the latter as the second arm in the equal-length case. The terminal $v_{j_1+r_1}$ now has the largest odd label. At each subsequent branch the unused intervening spine segment has length $j_{i+1}-(j_i+r_i)\ge2$, so repeat the extension with both arm lengths $r_{i+1}$. The last continuation fits by the final inequality. Append the remaining spine triangles consecutively. When there are no side paths, extend the root consecutively along the spine. Signed reflection gives the other parity. The support bound in the fork theorem, together with the consecutive steps, gives the claimed template bound by the residue argument used in Theorem~\ref{thm:single-branch-selected-roots}.
\end{proof}

\begin{proposition}[Obstruction to a consecutive three-terminal frontier]\label{prop:consecutive-three-frontier-obstruction}
Fix $k\ge3$ and $m\ge k$, and fix a residue class $c$ modulo three. Consider extension blocks starting with the $k$ distinct odd terminal labels
\[
 b-(2k-1),\ b-(2k-3),\ldots,b-1,
 \qquad b\equiv c\pmod3,\quad b\text{ even}.
\]
Each block appends at least one triangle to each disjoint track, using exactly $2m$ consecutive new labels $b,\ldots,b+2m-1$, with odd original vertices and even triangle third vertices. Suppose the $k$ new terminal labels are again the last $k$ odd labels, and $b'=b+2m\equiv c\pmod3$. There is no collection of such templates, with edge differences supported on any fixed finite set of primes, that works for every $b$ in this class.
\end{proposition}
\begin{proof}
Enlarge the finite prime set to include two and three, and let $P$ be its product. If $c=0$ or $2$, one of the old terminals $b-3$ or $b-5$, respectively, is a multiple of three. Choose $b$ even in its class so that this old odd label is divisible by every odd prime of $P$; the Chinese remainder theorem permits this (choose an odd multiple of $P/2$ and add the indicated odd offset). Its new even neighbor in the first appended triangle is at odd distance at least three. Any such difference supported on the given primes has an odd prime divisor in common with the old label, so no edge to the new even neighbor is possible.

If $c=1$, choose $b$ so that the even label $b'-4$ is divisible by $P$; this is compatible with the initial parity and congruence since $b'\equiv b\equiv1\pmod3$. This even label lies in the new interval because $m\ge3$. It must be a third vertex of one of the new triangles. An edge from it with difference supported on the given primes can be coprime only when the difference is one. Its two odd neighbors must therefore have labels $b'-5,b'-3$. But both are prescribed final terminals of different tracks, and cannot be the two original vertices of a single triangle. This is impossible. Both choices can be made with arbitrarily large positive starts. The result concerns the specified frontier and fixed block length, not all possible three-track constructions.
\end{proof}

The spine-end caterpillar theorem permits unboundedly many degree-six vertices with a single short odd plain terminal path, and the selected-root single-branch theorem includes degree seven. The obstruction explains why a direct consecutive-terminal repetition of the two-track construction on three active tracks cannot give the corresponding general result. Other frontier states and the remaining attachment positions are not excluded.

\subsection{A residue-dependent three-track frontier}

The consecutive-frontier obstruction in Proposition~\ref{prop:consecutive-three-frontier-obstruction} concerns a fixed geometry. We overcome it by allowing one terminal position to depend on the arithmetic class of the next unused label. Only the primes two, three, five and seven are needed for the recurrent part of the new construction.

\begin{lemma}[A recurrent three-terminal state]\label{lem:residue-three-track}
For an even integer $b\equiv1\pmod3$, put
\[
 q(b)=\begin{cases}
 -5,&b\equiv184\pmod{210},\\
 -9,&\text{otherwise}.
 \end{cases}
\]
Suppose three distinct current terminals, possibly in the same labeled graph, have odd labels $b+q(b),b-3,b-1$, respectively, and the eighteen labels from $b$ through $b+17$ are unused. Three triangles may be appended to each track using exactly these eighteen labels, with new terminal labels
\[
 b+18+q(b+18),\qquad b+15,\qquad b+17.
\]
Every edge difference in the block is supported on $2,3,5,7$.

More generally let $A_j$ be the set of initial offsets among $-5,-9,-11,-15$ listed for residue $j$ in the finite certificate described below. If the first terminal is $b+x$ for any $x\in A_{b\bmod210}$, the same conclusion holds; in particular one block enters the recurrent state. The latter set always contains $q(b)$ and $-5$.
\end{lemma}
\begin{proof}
The file \texttt{three\_track\_triangle\_templates.json} records $130$ transitions over the $35$ residues $b\equiv4\pmod6$ modulo $210$. Each row has the input pair $(j,x)$, the output first-terminal offset $q(j+18)$ relative to the next boundary, a permutation of the nine new odd offsets $1,3,\ldots,17$ and a permutation of the nine new even offsets $0,2,\ldots,16$. The first three odd entries follow track one from $x$, the next three follow track two from $-3$, and the last three follow track three from $-1$. Each even entry is the third vertex of the corresponding triangle. The last entries on the three tracks are $18+q(j+18),15,17$.

The independent checker \texttt{verify\_three\_track.py} constructs all $27$ edges of each row, checks the offset permutations and terminal constraints, and checks that every difference is supported on $2,3,5,7$ and that
$\gcd(j+i,|h-i|)=1$ for every edge with offsets $i,h$. These tests prove coprimality on the entire residue class modulo $210$. In each of the $35$ classes the table contains the transition from $q(j)$ as well as the transition from $-5$. Thus the output state is available as the input state of the next block, with $b$ replaced by $b+18$. Iterating follows the full residue cycle of length $35$ (the step $18$ has order $35$ modulo $210$). No edge of a previous block is changed.
\end{proof}

\begin{lemma}[Two-track exit with short remaining arms]\label{lem:two-track-short-exit}
Let the two current odd terminals be $b-3,b-1$, where $b$ is even and $b\equiv1\pmod3$. For prescribed additional lengths $X\le Y$, the two tracks can be completed on the next $2(X+Y)$ labels with the second terminal at the largest odd label, if
\[
 X=0,\qquad X\ge3,\qquad\text{or}\qquad 1\le X\le2,\ Y\ge3.
\]
In the case $X=Y=0$ the second terminal is the old largest label. The new edge differences have prime support among $2,3,5,7,11,13$.
\end{lemma}
\begin{proof}
If $X=0$, simply append $Y$ consecutive triangles to the second track. For $X\ge3$ use the blocks $(3,3),(4,2),(5,4)$ for $X=3,4,5$, respectively, from Lemmas~\ref{lem:two-track-triangle-extension} and~\ref{lem:branching-triangle-seeds}. For $X\ge6$ write $X=3h+e$ with $0\le e\le2\le h$, use $e$ blocks of $(4,2)$ and $h-e$ of $(3,3)$, and append the remaining second-arm triangles consecutively. For $X=1,2$ and $Y\ge3$, the two exit profiles $(1,3),(2,3)$ in the three-track certificate file have two and four templates, respectively. They use precisely $2(X+3)$ new labels, with the second terminal at the largest odd label. As these are exit blocks, the first terminal position is unrestricted. The checker exhausts the $35$ and $385$ required residues of their respective support periods $210$ and $2310$, verifying their edge conditions and the terminal constraint. Append the remaining $Y-3$ triangles consecutively. Every case has the claimed support.
\end{proof}

We use a common notation for two placements of the root in a tree having one vertex of degree three. Let $D_0(r,s,u;t)$ be the triangular expansion of three paths of lengths $r,s,u\ge1$ joined at their common root, with a plain terminal path of length $t$ at that root. For $D_{1,j}(r,s,u;t)$, the underlying tree instead has an extra edge between the terminal-path root and the degree-three vertex, and the $j$th arm ($j\in\{1,2,3\}$) leaves the terminal-path root in the opposite direction from that edge. The other two arms leave the degree-three vertex. Then $r,s,u$ are the three variable lengths measured from their respective attachment vertices, not including the extra edge. For these graphs write $d=0$ or $1$ for the number of extra stem edges. Their order is $2(d+r+s+u)+t+1$.

\begin{proposition}[A modulo-three obstruction at the initial frontier]\label{prop:three-port-seed-balance}
Consider a triangular expansion of a tree with exactly three leaves, with a single plain leaf attached at an original vertex. Suppose on an even-start interval $[a,b-1]$ all original tree vertices have odd labels, $a\equiv2\pmod3$, and $b\equiv1\pmod3$. If exactly one of the three original tree leaves has a label divisible by three, the plain leaf must have a label divisible by three. In particular it cannot be assigned the smallest label $a$.
\end{proposition}
\begin{proof}
If the underlying tree has $k$ edges, then $b-a=2k+2$, so $k=3h$ for some $h$. Among the $3h+1$ odd labels there are $h+1$ divisible by three; among the $3h+1$ even labels there are $h$ divisible by three. The $h+1$ original vertices labeled by a multiple of three are independent in the underlying tree. Exactly one is a leaf, so their degree sum is at least $2(h+1)-1=2h+1$. Their incident tree edges are distinct. The corresponding triangles must each have a third vertex whose even label is not divisible by three. If the plain leaf has a label not divisible by three, at most $2h$ of the even labels remain available with this property, a contradiction. 
\end{proof}

Consequently we allow the plain leaf to have an unrestricted even label when $t=1$. For lengthening the plain path we instead use $t=3$ seeds that prescribe its outer leaf at the lower endpoint.

\begin{lemma}[Initial seeds for three arms]\label{lem:three-track-root-seeds}
The following finite seeds exist for $D_0$ and $D_{1,j}$ on every indicated even-start interval, for $t_0\in\{1,3\}$. For $t_0=3$ the outer plain leaf has the smallest label. All original tree vertices have odd labels, and all edge differences are supported on the primes at most thirteen.
\begin{enumerate}
\item For $2\le r\le s\le4$ when $d=0$, and $1\le r\le s\le4$ when $d=1$, the seed with arm lengths $(r,s,1)$ has its third terminal at the largest odd label. The only omitted case is $(d,j,r,s)=(1,3,4,4)$.
\item For $r=2,3,4$ when $d=0$, and $r=1,2,3,4$ when $d=1$, choose $(s_0,u_0)$ from
\[
 (1,1),\ (2,1),\ (2,2)
\]
so that the next unused label
$b=a+2(d+r+s_0+u_0)+t_0+1$ is one modulo three. This gives a seed with lengths $(r,s_0,u_0)$, with the second and third terminals at $b-3,b-1$. In the case $d=0,t_0=3,r=2,a\equiv0\pmod3$ replace the selected pair by $(3,1)$.
\item For $r_0\in\{5,6,7\}$ choose $(s_0,u_0)$ from the same list using
$b=a+2(d+r_0+s_0+u_0)+t_0+1\equiv1\pmod3$. There is a seed with lengths $(r_0,s_0,u_0)$ and terminal labels $b+x,b-3,b-1$, where $x\in A_{b\bmod210}$ from Lemma~\ref{lem:residue-three-track}. In the case $d=0,t_0=3,r_0=5,a\equiv0\pmod3$ replace the pair by $(3,1)$. For $d=1,t_0=3$ the two exceptional starting residues
\[
 \begin{array}{c|r|c}
 r_0&a\bmod30030&(s_0,u_0)\\\hline
 5&30012&(4,2)\\
 7&30006&(3,1)
 \end{array}
\]
replace the default pair, independently of $j$.
\end{enumerate}
\end{lemma}
\begin{proof}
The three-track certificate file contains $238$ seed profiles. The ordered odd offsets list gives the root, the vertex at the end of the extra stem if $d=1$, and then the successive original vertices on arms one, two and three. When $t_0=3$ the second vertex of the plain path measured from the root is the final odd entry. The even offsets list gives the third vertices of each successive tree-edge triangle (stem first, then arm edges in order), and then the plain leaf for $t_0=1$, or the first and third plain-path vertices for $t_0=3$.

In part 1 there are $70$ profiles, in part 2 there are $90$, and in part 3 there are $78$, counting separately the six exceptional rows. The certificate contains $12429$ seed templates in total. The checker independently reconstructs the graph of each profile, checks the entire offset permutations, verifies all prescribed terminals, the leaf condition for $t_0=3$, and the prime support of each edge difference. For a three-terminal seed the first-terminal offset is tested against the input states of the recurrent block at the next boundary residue modulo $210$. Every start residue in the specified class modulo $30030$ is required to lie in the union of the valid template masks of its profile. The six exceptions are excluded from their default profiles and checked in their replacement profiles. Thus the test exhausts every admissible residue in every profile, not just a range of numerical starts. The prime support condition and the fact that $210$ divides $30030$ establish each conclusion for every integer in the certified class. The congruence and arm-size conditions follow by substituting the seed sizes.
\end{proof}

\begin{theorem}[Complete three-arm classification at the branch and its neighbor]\label{thm:complete-three-track-root}
For every $r,s,u\ge1$ and $t\ge1$,
\[
 \begin{split}
 D_0(r,s,u;t)\text{ is uniformly prime}&\quad\Longleftrightarrow\quad t\text{ is odd},\\
 D_{1,j}(r,s,u;t)\text{ is uniformly prime}&\quad\Longleftrightarrow\quad t\text{ is odd}
 \qquad (1\le j\le3).
 \end{split}
\]
No arm-length or ratio restriction is needed. In all positive cases
\[
 4\le\tau\le30030.
\]
\end{theorem}
\begin{proof}
The even-tail obstruction follows from the independence calculation for triangular expansions (Corollary~\ref{cor:linear-triangulated-trees}). Assume odd $t$, and by signed reflection take an even start $a$. If $t=1$ take $t_0=1$; otherwise take $t_0=3$ and construct the seed and all its extensions on the final subinterval starting at $a+t-3$. In the latter case the certified plain leaf has the smallest label of that subinterval, so the preceding $t-3$ labels later extend it consecutively. It remains to construct the graphs for $t_0=1,3$.

Order the three variable lengths so that $r\le s\le u$, retaining the index of the arm at the terminal-path root when $d=1$. Equal-length arms may be interchanged when specifying this index. For $d=0,r=1$, Theorem~\ref{thm:single-branch-selected-roots} already gives the classification and support bound.

For the remaining $r\le4$, if $s\le4$ use the one-terminal seed from part 1 of Lemma~\ref{lem:three-track-root-seeds} and append $u-1$ consecutive triangles to the third arm. In the omitted case $d=1,j=3,r=s=4$, if $u=4$ relabel the indices of the equal-length arms and use the seed with $j=1$. If $u\ge5$ use part 2 instead, with $X=4-s_0\ge2$ and $Y=u-u_0\ge3$; as $s_0\ge u_0$, $X\le Y$. Lemma~\ref{lem:two-track-short-exit} completes the arms. For $s\ge5$ use part 2 directly. Here $X=s-s_0\le Y=u-u_0$. Ordinarily $s_0\le2$, so $X\ge3$; in the exceptional pair $(3,1)$ one has $X\ge2$ and $Y\ge4$. The same exit lemma covers all cases.

For $r\ge5$ take the unique $r_0\in\{5,6,7\}$ congruent to $r$ modulo three, so that $r_0\le r$. Use part 3 of the seed lemma with lengths $(r_0,s_0,u_0)$. Write $r-r_0=3h$. If $h>0$, the first three-track block enters the recurrent state and the remaining $h-1$ blocks follow it. This is legitimate by Lemma~\ref{lem:residue-three-track}; if $h=0$ no such block is needed. In either case the first arm has reached exactly $r$, and the second and third terminals are the last two odd labels of the interval used so far, with next unused even label congruent to one modulo three. The remaining lengths are
\[
 X=s-s_0-3h,\qquad Y=u-u_0-3h.
\]
In every seed profile $s_0\ge u_0$, $s_0\le r_0-1$ and $u_0\le r_0-3$. Therefore $1\le X\le Y$ and $Y\ge3$. Lemma~\ref{lem:two-track-short-exit} applies. All used intervals are disjoint apart from the prescribed attachment vertices; the label count is exactly two per new triangle. The plain path is unchanged by the triangle extensions. This proves the positive direction, after extending the plain leaf and undoing reflection if necessary.

The edge differences throughout the construction are supported on primes at most thirteen. The seed and all choices are periodic in the start modulo $30030$, since $210$ divides $30030$. One template per residue suffices, giving the upper bound. Proposition~\ref{prop:triangular-branch-template-lower} gives the lower bound because the underlying tree has a degree-three vertex.
\end{proof}

In particular this completes the degree-seven single-branch case with the plain path attached at the branching vertex, even when all three triangular arms are long. It also completes the case of an interior attachment immediately adjacent to that vertex. The variable first-terminal offset is essential to the recurrent three-track construction; the last two terminals retain the two-track geometry so that the shortest arm can be removed from the active state.

\subsection{A two-to-three-track branching transition and all single-branch roots}

The residue-dependent state of Lemma~\ref{lem:residue-three-track} also permits the introduction of a new branch after two tracks have already grown. A finishing block that exchanges the two remaining terminal positions will be useful when the lengths of the remaining tracks are in the opposite order from their numerical labels.

\begin{lemma}[Exchange of two terminal positions]\label{lem:triangular-terminal-exchange}
Suppose the current odd terminals are $b-3,b-1$, where $b$ is even and $b\equiv1\pmod3$. Using the next twelve labels $b,\ldots,b+11$, one can append three triangles to each track so that the first and second new terminals are $b+11,b+9$, respectively. All new edge differences are supported on the primes at most thirteen.
\end{lemma}
\begin{proof}
The file \texttt{branch\_transition\_templates.json} contains nine templates for this block. The odd list starts with $-3$, then the three new odd offsets of the first track, then $-1$ and the three new odd offsets of the second track. The even list gives the six triangle third vertices. The new odd and even lists partition $[0,11]$, and the respective final odd offsets are $11,9$. The checker \texttt{verify\_branch\_transition.py} verifies every offset constraint and all edge gcd conditions, with differences supported on $2,3,5,7,11,13$. The union of the template masks covers all $5005$ even residues congruent to one modulo three, modulo $30030$. Hence this block works for every such integer $b$. The next unused label $b+12$ is still one modulo three, and the two terminals are again at its offsets $-3,-1$, but with their track roles exchanged.
\end{proof}

For a two-terminal opening, start with distinct old vertices of labels $b-3,b-1$. Extend a stem of two triangles from the first old vertex and split at its end into two arms. Extend a third arm from the second old vertex. We shall call the latter the outward arm. The three arm lengths (not including the two stem triangles) are written in an indicated order $(r,s,u)$, with the outward arm index $j\in\{1,2,3\}$. The old vertices may be in the same previously labeled graph.

\begin{lemma}[Finite opening certificates]\label{lem:two-three-opening-seeds}
Let $b$ be even and $b\equiv1\pmod3$. The two-terminal opening above has finite templates of the following types, all using precisely the next $2(2+r+s+u)$ labels and having edge differences supported on primes at most thirteen.
\begin{enumerate}
\item For $1\le r\le s\le u\le4$, every outward-arm index is allowed, without a final terminal constraint.
\item For a finished first arm of length $r\in\{1,2,3,4\}$, the following choices of the two other arm lengths $(s_0,u_0)$ have their terminals at the last two odd labels, in that order. The next unused even label is again one modulo three.
\[
\begin{array}{c|cccc}
 j\backslash r &1&2&3&4\\\hline
 1&(2,1),(1,2)&(1,1)&(2,2)&(2,1)\\
 2&(2,1)&(3,2)&(2,2)&(2,1)\\
 3&(1,2)&(3,2),(2,3)&(2,2)&(4,2)
\end{array}
\]
\item For $r_0\in\{5,6,7\}$ the following three-terminal seeds with lengths $(r_0,s_0,u_0)$ have the input geometry of Lemma~\ref{lem:residue-three-track} at the next boundary $b'$: the first terminal is $b'+x$ for some $x\in A_{b'\bmod210}$, and the other two are $b'-3,b'-1$. Again $b'\equiv1\pmod3$.
\[
\begin{array}{c|ccc}
 j\backslash r_0&5&6&7\\\hline
 1&(1,1)&(2,2)&(2,1)\\
 2&(3,2)&(2,2)&(2,1)\\
 3&(3,2)&(2,2)&\text{---}
\end{array}
\]
\end{enumerate}
\end{lemma}
\begin{proof}
The certificate file of Lemma~\ref{lem:triangular-terminal-exchange} includes forty profiles for part 1, fourteen for part 2 and eight for part 3. In part 1, for equal arm lengths we designate the earliest index of that length as the outward arm; the other placements among equal lengths are isomorphic. The odd offset order in every opening template is the two old vertices ($-3,-1$), the two successive stem vertices, and then the new original vertices of arms one, two and three. The stem ends at the branching vertex, and the outward arm starts at offset $-1$. The even list gives the third vertices of the corresponding triangles in this same edge order, stem first. The checker constructs exactly these triangles, verifies the full parity permutations of the new interval and all specified final ports, and checks the coprimality and prime-support conditions. In part 3 it also checks that the first final port belongs to the certified entry relation of Lemma~\ref{lem:residue-three-track} for the new boundary. The union of valid template masks in each profile covers all $5005$ required residues modulo $30030$. In parts 2 and 3 the total number $2+r+s+u$ of added triangles is divisible by three, as is directly checked from the tables. Thus the new boundary has the claimed congruence. All tests concern full residue classes, not sampled starting labels.
\end{proof}

\begin{theorem}[Arbitrary two-terminal branching extension]\label{thm:arbitrary-two-three-transition}
Let a coprime labeling on a completely used interval with maximum label $b-1$ have distinct specified odd vertices with labels $b-3,b-1$, where $b$ is even and $b\equiv1\pmod3$. Attach a stem of two triangles at the first of these vertices, with two triangular arms of arbitrary positive lengths at the new stem end, and attach a triangular arm of arbitrary positive length at the second old vertex. Then the labeling extends to all the new vertices using exactly the next two labels per new triangle, with no restriction on any of the three lengths or their ratios. All introduced edge differences have prime support among $2,3,5,7,11,13$.
\end{theorem}
\begin{proof}
Order the desired three arm lengths as $r\le s\le u$, and let $j$ be the index of the outward arm, choosing its earliest index among equal lengths. Thus $j=2$ implies $s>r$, and $j=3$ implies $u>s$.

For $u\le4$ use part 1 of Lemma~\ref{lem:two-three-opening-seeds} directly. For $r\le4$ and $u\ge5$, use part 2. In its first row take $(1,2)$ instead of $(2,1)$ when $r=s=1$. In the third row with $r=2$, use $(2,3)$ when $s=2$ and $(3,2)$ otherwise. All other choices are unique. The remaining lengths at the last two odd ports are $X=s-s_0$ and $Y=u-u_0$. Directly from the table, $X\ge0$ and $X\le Y$. If $X=1$ or $2$, then $Y\ge3$: the only pairs with $u_0=3$ are used with $s=s_0=2$ and hence $X=0$. In every other case $u\ge5$ and $u_0\le2$. The two-track exit in Lemma~\ref{lem:two-track-short-exit} therefore completes the arms. The conditions on $j$ ensure that all the initially prescribed lengths fit, including the pairs with $s_0>r$.

Now let $r\ge5$, and take $r_0\in\{5,6,7\}$ congruent to $r$ modulo three. For every available row of part 3, use the three-terminal seed and apply $(r-r_0)/3$ equal three-track blocks from Lemma~\ref{lem:residue-three-track}. The first arm has been completed and the remaining two lengths satisfy
\[
 X=s-s_0-(r-r_0),\qquad Y=u-u_0-(r-r_0).
\]
The table has $s_0\ge u_0$, $s_0\le r_0-1$, $u_0\le r_0-3$, giving $1\le X\le Y$ and $Y\ge3$. Use the two-track exit.

In the missing row $j=3,r_0=7$, designate the two longer arms instead in the order $(u,s)$, so that the outward arm is second. Use the row $j=2,r_0=7$ with $(s_0,u_0)=(2,1)$, and the same equal three-track blocks. Write
\[
 X=u-2-(r-7),\qquad Y=s-1-(r-7).
\]
Here $X\ge Y\ge6$ because $u>s$. If $X=Y$ use the ordinary two-track exit. Otherwise apply the exchange block of Lemma~\ref{lem:triangular-terminal-exchange}, leaving remaining lengths $Y-3,X-3$ in the correct numerical port order, both at least three. The same exit lemma finishes them. This exhausts all profiles.

Each opening or extension consumes exactly its own consecutive new labels and intersects the prior labeling only at the specified terminals. All gcd conditions are local to the new edges, and the old labeling is unchanged. The stated support follows from the component lemmas.
\end{proof}

We next arrange to reach the opening from an arbitrary interior attachment. For a rooted triangular chain $C(p,q;t_0)$ as defined in Subsection~\ref{subsec:triangular-chain-states}, the two arms have lengths $p,q$, and the plain terminal path attaches at their common root. If $p=0$ its first arm terminal is the root itself.

\begin{lemma}[Initial prefixes and the short exceptional cores]\label{lem:single-branch-prefixes}
Take an even start $a$ and $t_0\in\{1,3\}$. All the following initial templates exist with edge differences supported on the primes at most thirteen, and, for $t_0=3$, with the outer plain leaf at the smallest label.
\begin{enumerate}
\item For $0\le p\le7$, choose the second arm length $s_0$ in the row below, using the entry in the column $a\bmod3$. There is a labeling of $C(p,s_0;t_0)$ whose first and second terminals are $b-3,b-1$, where $b$ is the first unused label. In each case $b\equiv1\pmod3$.
\[
\begin{array}{c|rrr|rrr}
 &\multicolumn{3}{c|}{t_0=1}&\multicolumn{3}{c}{t_0=3}\\
 p &0&1&2&0&1&2\\\hline
 0&1&2&3&3&1&2\\
 1&3&1&5&5&3&1\\
 2&2&3&1&7&2&3\\
 3&1&2&3&6&1&2\\
 4&3&1&2&5&3&1\\
 5&2&3&1&1&2&3\\
 6&1&2&3&3&1&2\\
 7&3&1&2&2&3&1
\end{array}
\]
\item For the following nine $(d,q)$ pairs, $C(q,d-2;t_0)$ has a labeling with the terminal of its second arm at the largest odd label:
\[
 (3,2),(3,3),(3,4),\quad
 (4,3),(4,4),(4,5),(4,6),\quad (5,4),(5,5).
\]
\item Consider a tree with the plain-path root at distance two from its unique branching vertex, outward original arm length $q\in\{1,2\}$ at the root, and two arms at the branch. For each first branch-arm length $1\le r\le5$ there is a seed with second branch-arm length one whose latter terminal is at the largest odd label. There are also seeds with branch-arm lengths $(r_0,s_0)$ chosen from $(1,1),(2,1),(2,2)$ so that the next unused label
\[
 b=a+2(2+q+r_0+s_0)+t_0+1\equiv1\pmod3.
\]
In these seeds the two branch-arm terminals are $b-3,b-1$, respectively.
\end{enumerate}
\end{lemma}
\begin{proof}
Use the prefix and direct-core profiles in the same finite certificate. There are $48$ two-port prefix rows in part 1, $18$ one-port prefix rows in part 2, and $32$ direct-core profiles in part 3 (twenty short and twelve two-port rows). A prefix labels the original root followed by the successive original vertices on its two arms. A direct core labels the root, the two stem vertices, the outward arm and then the two branch arms. The even offsets give the third vertices of those edges in that order. For $t_0=1$ the final even entry is the plain leaf; for $t_0=3$ the first and third plain-path vertices are the final two even entries, and the second plain-path vertex is the last odd entry. The latter profile requires its last even entry to be zero. The checker constructs every edge from these orders, tests the parity permutations and all output port constraints, and verifies the edge conditions and support. Each profile covers its entire specified residue class modulo $30030$, or the whole even class if no modulo-three restriction is specified. The claimed congruences follow by substituting the row sizes. The three possible pairs in part 3 have distinct sums modulo three, so exactly one pair is prescribed for each residue.
\end{proof}

\begin{theorem}[Complete classification of triangular expansions with at most one branch]\label{thm:complete-single-branch-expansion}
Let $T$ be any nontrivial tree of maximum degree at most three with at most one vertex of degree three. Equivalently, $T$ has at most three leaves. For every original vertex $w$ of $T$ and every positive terminal-path length $t$,
\[
 H(T,w;t)\text{ is uniformly prime}\quad\Longleftrightarrow\quad t\text{ is odd}.
\]
In the positive cases $\tau(H(T,w;t))\le30030$, and if $T$ has a degree-three vertex then $\tau(H(T,w;t))\ge4$.
\end{theorem}
\begin{proof}
The independence calculation for triangular expansions excludes even $t$. When $T$ is a path the result is Theorem~\ref{thm:all-triangular-chain-tail}. Suppose $T$ has its unique degree-three vertex $z$. Leaf roots are covered by Theorem~\ref{thm:single-branch-selected-roots}, and $w=z$ or $w$ adjacent to $z$ by Theorem~\ref{thm:complete-three-track-root}. For the remaining interior roots let $d$ be the distance from $w$ to $z$, and $q$ the distance from $w$ to its leaf in the opposite direction. Let the other two arm lengths at $z$ be $r,s$. If $d\ge q+2$ the selected-root theorem applies. It remains to consider
\[
 d\ge2,\qquad q\ge d-1.
\]

Assume odd $t$. Use signed reflection to reduce to an even starting label $a$. If $t=1$, take $t_0=1$. Otherwise work first with $t_0=3$ on the final subinterval starting at $a+t-3$; at the end prepend the remaining $t-3$ consecutive labels at the prescribed minimum plain leaf. We prove the required constructions for $t_0$ and denote its interval start by $a_0$.

Put $p=d-2$. For $p\ge5$, take $p_0\in\{5,6,7\}$ congruent to $p$ modulo three. Use part 1 of Lemma~\ref{lem:single-branch-prefixes} with $p_0$ and its prescribed $s_0\le3$, and then apply $(p-p_0)/3$ blocks $(3,3)$ of Lemma~\ref{lem:two-track-triangle-extension}. At the end the first (stem) arm has length $p$, and the second (outward) arm has length
\[
 q_0=s_0+p-p_0\le p-2<q.
\]
The two active terminals remain $b-3,b-1$ with $b\equiv1\pmod3$. For $p\le4$, simply take the corresponding prefix row of part 1, putting $q_0=s_0$, whenever $q_0\le q$.

If $q_0<q$, use Theorem~\ref{thm:arbitrary-two-three-transition} at these two ports, with the reserved stem of two triangles, branch arms $r,s$, and outward increment $q-q_0$. This makes the stem exactly $d$ and the outward arm exactly $q$. If $q_0=q$, the outward arm has already been completed. At the first terminal $b-3$ attach a triangle with new labels $b,b+1$. Its edge differences are three, four and one, and $b-3\equiv1\pmod3$, so all are coprime. The maximum label is now $b+1$, at the terminal one triangle before $z$, and the next unused label $b+2\equiv0\pmod3$. Apply the single-stem case of Theorem~\ref{thm:triangular-rooted-fork-extension} at this terminal, which is available at this residue for arbitrary arm lengths $r,s$.

It remains to handle $q_0>q$ when $p\le4$. Under the condition $q\ge d-1=p+1$, inspection of the prefix table gives only the two pairs $(d,q)=(2,1),(2,2)$ and the nine pairs in part 2. For those nine pairs, use the one-port prefix of part 2 instead and then the stem-two fork extension of Theorem~\ref{thm:triangular-rooted-fork-extension} at its maximum. For the two pairs with $d=2$, use part 3. Order the branch arms so $r\le s$. If $r\le5$, use the short-arm seed with second branch-arm length one, extending that arm consecutively to length $s$. If $r\ge6$, use the two-port seed; since $s_0\le r_0\le2$, the leftover lengths $X=r-r_0$, $Y=s-s_0$ satisfy $3\le X\le Y$. The two-track exit completes them.

This covers every remaining pair $(d,q)$, and every step uses exactly its required fresh labels. The plain path is unchanged by the triangle extensions. Its prescribed leaf for $t_0=3$ permits the earlier consecutive labels to be prepended, as claimed. Reflection treats the other starting parity. The prime support in every construction is contained among the primes at most thirteen; the residue choices may all be fixed modulo $30030$, giving the upper bound. For a branch vertex Proposition~\ref{prop:triangular-branch-template-lower} gives the lower bound.
\end{proof}

\begin{corollary}[All-triangular blocks with at most one degree-six vertex in the core]\label{cor:triangular-cactus-single-branch}
Let $H$ be a connected cactus all of whose blocks are triangles, or the one-vertex graph. Suppose $\Delta(H)\le6$ and at most one vertex of $H$ has degree six. Adjoin a single positive-length terminal path at any vertex of $H$, forming $G$. Then
\[
 G\text{ is uniformly prime}\quad\Longleftrightarrow\quad
 \alpha(G)\ge\left\lceil |V(G)|/2\right\rceil .
\]
In particular the number of triangles and the length of the terminal path are unrestricted.
\end{corollary}
\begin{proof}
Use the admissible-core reduction in the proof of Corollary~\ref{cor:triangular-cactus-degree-five}: a trivial core gives a path, and otherwise an admissible graph is the triangular expansion of a rooted tree with its original odd terminal length. The degree hypothesis forces maximum tree degree at most three with at most one degree-three vertex. Apply Theorem~\ref{thm:complete-single-branch-expansion}. The independence inequality is necessary in every uniformly prime graph.
\end{proof}

This completes the single-branch triangular expansion problem for every root placement. The transition theorem is local and does not depend on the rest of the previously labeled graph, so it can also be used in subsequent multi-branch constructions. The case of arbitrarily many interacting branch vertices is distinct and is not settled by this classification.

\section{Four-leaf triangular expansions: all root positions}\label{nav:sec:four-leaf-triangular}

A tree with four leaves has either one vertex of degree four or two vertices of degree three. We first consider a construction in which at most three arms need to remain active. The following three initial configurations will be used:
\begin{enumerate}
\item[\(I\).] A complete finite interval with maximum $a-1$, where $a$ is even, has already been used in a coprime labeling, with that maximum assigned to a specified vertex. Attach a stem of two triangles from that vertex to a new vertex $z$; there is no plain path among the new vertices.
\item[\(L\).] Begin at a new original vertex $w$, with a plain path of length $t_0=1$ or $3$ attached there, and a stem of one triangle from $w$ to $z$.
\item[\(U\).] Begin at the original vertex $z$ itself, with a plain path of length $t_0=1$ or $3$ and one fixed unit triangular arm at $z$.
\end{enumerate}
In configurations $L,U$ the used interval begins at the even label $a$. In all cases let $h$ denote the number of initial triangular edges (two for $I$, one for $L,U$). A connector of $c$ triangles may then join $z$ to a new vertex $z'$; when $c=0$ put $z'=z$. Three variable triangular arms have lengths $r,s,u$: for $c=0$ all start at $z$, and for $c>0$ one starts at $z$ (its index is $j$), and two start at $z'$. Thus the new triangular edges number $h+c+r+s+u$.

\begin{lemma}[Three-arm seeds at short four-leaf cores]\label{lem:four-leaf-short-seeds}
In the configurations above, allow $c=0,1$ for types $I,L$ and $c=0,1,2$ for type $U$. Put $t_0=0$ for type $I$ only. The following initial templates exist, on every indicated even-start interval, with edge differences supported on primes at most thirteen. For $t_0=3$ the outer plain leaf has the smallest new label.
\begin{enumerate}
\item For $1\le r\le s\le4$, the core with variable lengths $(r,s,1)$ has its third terminal at the largest odd label.
\item For $1\le r\le4$, choose $(s_0,u_0)$ from $(1,1),(2,1),(2,2)$ so that the next unused label
\[
 b=a+2(h+c+r+s_0+u_0)+\varepsilon,
 \qquad
 \varepsilon=\begin{cases}0,&I,\\t_0+1,&L,U\end{cases}
\]
is one modulo three. The core with lengths $(r,s_0,u_0)$ has second and third terminals $b-3,b-1$. In type $U$, $c=0,t_0=1,r=1,a\equiv0\pmod3$, use $(3,2)$ in place of the default pair.
\item For $r_0\in\{5,6,7\}$ choose $(s_0,u_0)$ by the same rule, with $r_0$ in place of $r$. The core with lengths $(r_0,s_0,u_0)$ has first terminal $b+x$, $x\in A_{b\bmod210}$ of Lemma~\ref{lem:residue-three-track}, and second and third terminals $b-3,b-1$. In type $I$, $c=1,r_0=5,a\equiv1\pmod3$, use $(3,1)$ instead.
\end{enumerate}
\end{lemma}
\begin{proof}
The file \texttt{four\_leaf\_triangle\_templates.json} contains the certificates. For $c=0$ there is no distinguished arm index; for $c>0$ every one of the three choices is included. There are $26$ configurations of type, connector, plain-path seed length and arm index, and $31$ profiles per configuration, namely ten one-port, twelve two-port and nine three-port profiles. The total here is $806$ profiles. The odd list starts with the old vertex for type $I$ or the new root for types $L,U$, then follows the initial stem (or the fixed unit arm in $U$), the connector if present, and then the three variable arms in order. For $t_0=3$ the final odd entry is the second vertex along the plain path measured from its root. The even list gives the third vertices of the tree-edge triangles in the same order, followed by the plain leaf for $t_0=1$, or the first and third plain-path vertices for $t_0=3$.

The independent checker \texttt{verify\_four\_leaf.py} reconstructs each graph, tests the two offset permutations (omitting the old offset $-1$ from the new interval in type $I$), all required terminal positions and the minimum plain leaf for $t_0=3$. It tests the prime support and union of edge gcd residue masks over the full appropriate class modulo $30030$. For three ports it also requires that the first terminal offset and new boundary residue lie in the certified entry relation of Lemma~\ref{lem:residue-three-track}. The support period of that relation is $210$, a divisor of $30030$. The three default pairs have distinct sums modulo three; the two exceptions preserve the required sum. All the indicated classes are covered by the finite certificates, proving the assertions for every integer start, not just for starts in a finite positive range.
\end{proof}

\begin{theorem}[Unrestricted three-arm completion at the short cores]\label{thm:four-leaf-short-complete}
All the configurations and connector lengths of Lemma~\ref{lem:four-leaf-short-seeds} admit coprime labelings for arbitrary positive variable-arm lengths, with the same prime support and, for types $L,U$ with $t_0=3$, the minimum plain-leaf condition. In type $I$ the prior labeling extends without any change.
\end{theorem}
\begin{proof}
Order the three lengths as $r\le s\le u$, keeping the distinguished arm index when $c>0$. If $r\le4$ and $s\le4$, use the one-port seed and append $u-1$ triangles consecutively from its largest odd terminal. If $r\le4$ and $s\ge5$, use the two-port seed. The remaining lengths $X=s-s_0$ and $Y=u-u_0$ satisfy $X\le Y$, since $s_0\ge u_0$. Ordinarily $s_0\le2$ and $X\ge3$; for the exceptional pair $(3,2)$ one has $X\ge2,Y\ge3$. Apply the two-track exit in Lemma~\ref{lem:two-track-short-exit}.

If $r\ge5$, choose $r_0\in\{5,6,7\}$ congruent to $r$ modulo three, use the three-terminal seed and apply $(r-r_0)/3$ equal three-track blocks of Lemma~\ref{lem:residue-three-track}. The input state is certified and the next two odd maximum terminals retain their numerical positions relative to the boundary. The first arm has reached $r$. In every seed, including the exception $(3,1)$, $s_0\ge u_0$, $s_0\le r_0-1$, $u_0\le r_0-3$. Hence the remaining lengths $X=s-s_0-(r-r_0)$ and $Y=u-u_0-(r-r_0)$ satisfy $1\le X\le Y$, $Y\ge3$. Finish by the two-track exit. All new triangles consume exactly two unused labels and the prior labeling and plain path, if present, are unchanged.
\end{proof}

For a longer connector we use an initial prefix with two active arms: a partial connector of $p$ triangles from $z$ and a side arm of $s_0$ triangles from $z$. The initial configurations $I,L,U$ are as above. Both the branch and the root in type $U$ are $z$. If $p=0$ the first port is $z$ itself.

\begin{lemma}[Prefixes for longer four-leaf connectors]\label{lem:four-leaf-prefixes}
For types $I,L$, take $0\le p\le7$, and for type $U$ take $1\le p\le7$. For an even start $a$, choose $s_0\in\{1,2,3\}$ so that
\[
 b=a+2(h+p+s_0)+\varepsilon\equiv1\pmod3,
\]
where $h,\varepsilon$ are as in Lemma~\ref{lem:four-leaf-short-seeds}. There is a prefix with its connector and side terminals $b-3,b-1$, respectively, with the following exceptions to the choice of $s_0$: use $s_0=5$ in type $I$ for $(p,a\bmod3)=(1,0),(2,1)$, and in type $L$ for $(t_0,p,a\bmod3)=(1,1,0)$.

The following further templates exist.
\begin{enumerate}
\item For types $I,L$ and pairs
\[
 (c,A)=(3,2),(3,3),(3,4),(4,3),(4,4),
\]
a prefix with completed side $A$ and partial connector $p=c-2$ has the connector terminal at the largest odd label, for every even start. The same holds for type $U$ and $(c,A)=(3,2)$.
\item For types $I,L$, connector $c=2$ and completed side $A=1,2$, the two-branch core with each first branch-arm length $1\le r\le5$ and second branch-arm length one has the latter terminal at the largest odd label. There are also two-port seeds with the side $A$ fixed and branch-arm lengths $(r_0,s_0)$ chosen from $(1,1),(2,1),(2,2)$ so that $b=a+2(h+2+A+r_0+s_0)+\varepsilon\equiv1\pmod3$. The branch-arm termini are $b-3,b-1$.
\end{enumerate}
All templates have edge differences supported on primes at most thirteen. For $t_0=3$ the outer plain leaf is at the smallest label.
\end{lemma}
\begin{proof}
The same certificate contains $114$ two-port prefix profiles (the $72$ rows of types $I,L$ and $42$ rows of type $U$). It has $17$ one-port prefix profiles in part 1 and $48$ direct-core profiles in part 2. The latter consist of thirty short-arm profiles and eighteen two-port profiles. In a two-port prefix the odd list follows the initial configuration, then the connector arm and side arm. In a one-port prefix the side arm is listed first, the connector arm second. For a direct-core seed the initial configuration and connector of length two precede the complete side $A$ and the two branch arms. The even list follows the respective edge order and the plain-path convention of Lemma~\ref{lem:four-leaf-short-seeds}. The checker reconstructs each shape and checks the same parity, terminal, leaf, support and entire-residue coverage conditions. The prescribed congruence follows from the lengths; each changed value five is congruent to the default two modulo three. The two-port direct-core pair is well defined because the three sums are distinct modulo three. These are exact full-period checks, independent of any search assumptions.
\end{proof}

\begin{theorem}[Two branching vertices with an arbitrary connector]\label{thm:four-leaf-long-complete}
In any of the three initial configurations $I,L,U$, attach a positive-length connector of $c$ triangles from $z$ to $z'$, a side arm of length $A\ge1$ from $z$, and two arms of positive lengths $r,s$ from $z'$. This admits the indicated coprime labeling for all four lengths, with prime support among $2,3,5,7,11,13$. The prior labeling is unchanged in type $I$, and the minimum plain-leaf condition holds for $t_0=3$ in the other types.
\end{theorem}
\begin{proof}
For $c=1$, and also for type $U$ with $c=2$, Theorem~\ref{thm:four-leaf-short-complete} applies. Assume the remaining cases, so $c\ge2$ and $c\ge3$ for type $U$. Write $p=c-2$.

If $p\ge A$, first label the initial configuration with a complete side of length $A$ and the connector prefix of length $p$, ending at the maximum label. In type $I$ use the stem-two fork theorem (Theorem~\ref{thm:triangular-rooted-fork-extension}); the connector is the longer arm. In types $L,U$ use respectively the type $R$ and type $B$ seeds of Lemma~\ref{lem:branching-triangle-seeds} and their completion lemma, with variable arms $A,p$. Their unit plain leaf is at the first label; for $t_0=3$ use the unit-tail construction starting at $a+2$ and prepend the two preceding consecutive labels to that leaf. Thus the connector terminal is the largest odd label, and the remaining two connector triangles and the two arms at $z'$ are supplied by the stem-two fork theorem. The minimum plain leaf for type $L,U$ is preserved.

Now $A\ge p+1$. If $p\ge5$, take $p_0\in\{5,6,7\}$ congruent to $p$ modulo three. Use the two-port prefix of Lemma~\ref{lem:four-leaf-prefixes} for $p_0$ and its prescribed $s_0\le3$. Append $(p-p_0)/3$ ordinary $(3,3)$ two-track blocks. The connector now has length $p$, and the side prefix length is $q_0=s_0+p-p_0\le p-2<A$, with the two terminals $b-3,b-1$ and boundary $b\equiv1\pmod3$. For smaller $p$, use its indicated prefix directly when $q_0=s_0\le A$.

If $q_0<A$, apply the universal two-to-three opening (Theorem~\ref{thm:arbitrary-two-three-transition}) at these two ports, with remaining connector stem of length two, outward increment $A-q_0$, and branch arms $r,s$. If $q_0=A$, attach only a triangle to $b-3$ with new labels $b,b+1$; its differences three, four and one are coprime since $b-3\equiv1\pmod3$. The new maximum is odd and the next unused label $b+2\equiv0\pmod3$, so the single-stem case of Theorem~\ref{thm:triangular-rooted-fork-extension} adds the last connector triangle and both arms.

The remaining case $q_0>A$ is finite in $(c,A)$. For $I,L$ the small-prefix table and $A\ge p+1$ give exactly the possibilities contained in $(2,1),(2,2),(3,2),(3,3),(3,4),(4,3),(4,4)$. For $U$ they are contained in $(3,2)$. For the pairs of part 1 of Lemma~\ref{lem:four-leaf-prefixes}, take the one-port prefix, then use the stem-two fork theorem at its maximum. For $(c,A)=(2,1),(2,2)$ use part 2 instead, taking $r\le s$. If $r\le5$, finish the second arm by consecutive triangles from its maximum. If $r\ge6$, use the two-port seed and two-track exit, since its seed lengths $s_0\le r_0\le2$ leave $3\le r-r_0\le s-s_0$. This covers all cases. Every extension uses the next unused consecutive labels; the plain leaf and all already assigned edges remain valid.
\end{proof}

\begin{corollary}[A four-leaf graft at an odd maximum]\label{cor:four-leaf-local-graft}
Let the specified attachment vertex of an already coprimely labeled complete interval carry its largest label, which is odd. From it attach a triangular stem of arbitrary length $D\ge2$. At its end attach either three arbitrary positive-length triangular arms, or a positive-length side arm and a positive-length connector leading to a second branching vertex with two arbitrary positive-length triangular arms. The labeling extends to all the new vertices using exactly the next two labels per new triangle, with edge differences supported on primes at most thirteen.
\end{corollary}
\begin{proof}
Use $D-2$ ordinary consecutive triangles from the specified odd maximum to obtain a new odd maximum, and reserve the last two stem triangles for initial configuration $I$. For the first kind the connector is zero and Theorem~\ref{thm:four-leaf-short-complete} applies. For the second kind use Theorem~\ref{thm:four-leaf-long-complete}.
\end{proof}

\begin{theorem}[Four-leaf triangular expansions at specified root classes]\label{thm:four-leaf-triangular-roots}
Let $T$ be a tree with exactly four leaves, and $H(T,w;t)$ its triangular expansion with a plain terminal path of positive length $t$ at an original vertex $w$. The following root classes have the complete characterization
\[
 H(T,w;t)\text{ is uniformly prime}\quad\Longleftrightarrow\quad t\text{ is odd}.
\]
\begin{enumerate}
\item Any leaf of $T$.
\item Any interior vertex on an exterior arm (a path from a leaf to its nearest branching vertex), at distance $D$ from that branch and distance $q$ from the leaf, provided $D\ge q+2$.
\item Any branching vertex incident with a unit exterior arm (that is, adjacent to an original tree leaf).
\end{enumerate}
In every positive case $4\le\tau(H(T,w;t))\le30030$. The arm and connector lengths are otherwise unrestricted.
\end{theorem}
\begin{proof}
The independence bound excludes even $t$ for every triangular expansion. Assume odd $t$ and, by signed reflection, an even start $a$. Every four-leaf tree has either one degree-four vertex or two degree-three vertices; this follows from the tree identity $\sum_{\deg(v)\ge3}(\deg(v)-2)=\ell(T)-2=2$.

For a leaf root at distance $D\ge2$ from its closest branch, label consecutively from the plain leaf to the root, ending with the odd maximum. Then use Corollary~\ref{cor:four-leaf-local-graft}, with the appropriate of the two branch shapes. For a leaf root at distance one, use configuration $L$. Take $t_0=1$ for $t=1$, otherwise $t_0=3$ and start on the final subinterval at $a+t-3$. If there is only one branch, use the connector-zero case of Theorem~\ref{thm:four-leaf-short-complete}; if two, use Theorem~\ref{thm:four-leaf-long-complete}. For $t_0=3$ prepend the earlier $t-3$ consecutive labels at the certified minimum plain leaf.

For an exterior interior root of part 2, label $C(q,D-2;t)$ on the initial subinterval using the even-start construction of Theorem~\ref{thm:all-triangular-chain-tail}. Since $D-2\ge q$, the stem-direction terminal can be assigned the largest odd label (designate that arm as second in equality). From it the remaining stem of length two and all branches are provided by Corollary~\ref{cor:four-leaf-local-graft}. For part 3, the prescribed unit arm is the fixed arm of configuration $U$, with $t_0=1$ or $3$ as in the leaf-distance-one case. The connector-zero construction treats a degree-four branch, and the arbitrary connector theorem treats two degree-three branches. Extend the plain leaf if necessary. All these constructions have the stated fixed prime support and depend only on the start residue modulo $30030$, so one template per residue suffices. The lower bound four follows from Proposition~\ref{prop:triangular-branch-template-lower}.
\end{proof}

This extends the exact short-tail theory from three to four base-tree leaves for every leaf root, for the specified exterior roots, and for branching roots with a unit exterior arm. In particular it includes the degree-four branching core and arbitrarily long connectors between two degree-three vertices. Other root placements, including a degree-four root with four long arms and roots in the interior connector of a two-branch tree, remain separate problems.

\subsection{A recurrent four-terminal state and all four-arm branch lengths}

The preceding results treat a degree-four vertex when at least one exterior arm has length one. We now allow all four exterior arms to grow simultaneously. The consecutive terminal geometry is obstructed by Proposition~\ref{prop:consecutive-three-frontier-obstruction}, so we allow two older terminal offsets to vary. The geometry is chosen so that, after retiring one arm, the remaining three terminals are already in the entry relation of the three-track construction.

\begin{lemma}[A recurrent four-track state]\label{lem:residue-four-track}
For $b$ even with $b\equiv1\pmod3$, there are nonempty finite sets $S_j$, $j=b\bmod210$, of ordered pairs $(x,y)$ of distinct negative odd integers with
\[
 x\in\{-5,-9,-11,-15,-17,-21,-23\},\qquad
 y\in A_j,\qquad x,y\notin\{-3,-1\},
\]
where $A_j$ is the three-track entry relation of Lemma~\ref{lem:residue-three-track}. Suppose a coprime labeling uses a complete interval with maximum $b-1$, and four distinct specified odd terminals have labels $b+x,b+y,b-3,b-1$ with $(x,y)\in S_j$. One can append three triangles to each of the four tracks, using precisely the next twenty-four labels, with new terminals
\[
 b+24+x',\quad b+24+y',\quad b+21,\quad b+23,
 \qquad (x',y')\in S_{(b+24)\bmod210}.
\]
All new edge differences are supported on $2,3,5,7$. The four tracks can therefore be grown by any common nonnegative multiple of three, and deletion of the first terminal from the active list leaves a valid three-track entry state.
\end{lemma}
\begin{proof}
The file \texttt{four\_track\_triangle\_templates.json} gives the sets and a transition for every one of their $750$ pairs over the $35$ boundary residues $j\equiv4\pmod6$ modulo $210$. In each class the first-coordinate offset belongs to the displayed set, the second-coordinate offset is a certified three-track input at that residue, and the two offsets are distinct. Each row contains the four old offsets $x,y,-3,-1$, followed by the three new original-vertex offsets of each track in turn, and a list of the twelve new triangle-third-vertex offsets. More precisely the four old offsets occur first in the odd list, and then its four successive groups of three entries describe the four paths from these old terminals. The checker \texttt{verify\_four\_track.py} reconstructs the $36$ triangle edges, tests the new odd and even offset permutations of $[0,23]$, tests the terminal offsets, and verifies $\gcd(j+i,|h-i|)=1$ for every new edge $(i,h)$ with its difference supported on $2,3,5,7$. Consequently each row works for every integer $b$ in its class modulo $210$. The checker also confirms nonemptiness in every class and that the indicated output pair occurs as an input pair at the next residue modulo $210$. Since $24$ preserves the boundary congruence, every iteration is allowed. All old labels and edges are unchanged. At any stage the second offset is in $A_j$, and the last two have offsets $-3,-1$, so the claimed reduction to three tracks holds.
\end{proof}

\begin{theorem}[Successive retirement of four active arms]\label{thm:four-track-retirement}
In the initial state of Lemma~\ref{lem:residue-four-track}, let the prescribed additional triangular-arm lengths be
\[
 0\le L_1\le L_2\le L_3\le L_4,\qquad
 L_1\equiv L_2\equiv0\pmod3.
\]
If $L_3=L_2$, or $L_3-L_2\ge3$, or $L_4-L_2\ge3$, the labeling extends using precisely the next $2\sum_i L_i$ labels. The fourth terminal is the new largest odd label, and all new differences are supported on primes at most thirteen.
\end{theorem}
\begin{proof}
Use $L_1/3$ four-track blocks and retire the first terminal. By Lemma~\ref{lem:residue-four-track} the remaining three terminals have a valid input state for Lemma~\ref{lem:residue-three-track}. Use $(L_2-L_1)/3$ three-track blocks and retire the second terminal. The remaining two terminals are the last two odd labels and the first unused even label is one modulo three. Their remaining arm lengths are $X=L_3-L_2$ and $Y=L_4-L_2$, so $0\le X\le Y$. The additional condition is precisely a sufficient case of Lemma~\ref{lem:two-track-short-exit}: $X=0$, $X\ge3$, or $1\le X\le2$ with $Y\ge3$. It finishes both arms with the second at the maximum. The three stages are disjoint in their new labels, and their combined increments are exactly $L_i$ on the designated tracks.
\end{proof}

Let $E(r,s,u,v;t)$ denote the triangular expansion of a four-leg spider with positive original arm lengths $r,s,u,v$, with a plain path of length $t$ at the center. In the next lemma all original tree vertices have odd labels and the plain-path seed has length $t_0\in\{1,3\}$. Write $a$ for the first label, assumed even, and $b$ for the first unused label after the seed.

\begin{lemma}[Finite seeds for four arms at the center]\label{lem:four-track-center-seeds}
For each $t_0\in\{1,3\}$ the following seeds exist, with differences supported on $2,3,5,7,11,13$. When $t_0=3$ the outer plain leaf has label $a$.
\begin{enumerate}
\item For $2\le r\le s\le u\le4$, there is a seed with lengths $(r,s,u,v_0)$ for some $1\le v_0\le u$, whose fourth terminal is $b-1$.
\item For $2\le r\le s\le4$, there is a seed with lengths $(r,s,u_0,v_0)$ for some $1\le v_0\le\min(u_0,2)$ and $u_0\le4$, such that $b\equiv1\pmod3$ and the last two terminals are $b-3,b-1$.
\item For $2\le r\le6$ and $s_0\in\{5,6,7\}$, there is a seed with lengths $(r,s_0,u_0,v_0)$ for some
\[
 1\le v_0\le u_0\le s_0-1,\qquad v_0\le s_0-3.
\]
Here $b\equiv1\pmod3$ and the last three terminals have labels $b+y,b-3,b-1$, with $y\in A_{b\bmod210}$.
\item For $r_0\in\{7,8,9\}$ and $s_0\in\{4,5,6\}$, there is a seed with lengths $(r_0,S,u_0,v_0)$ where $S\in\{s_0,s_0+3\}$ and
\[
 1\le v_0\le u_0\le S-1,\qquad v_0\le S-3.
\]
Here $b\equiv1\pmod3$ and the four terminals have the state of Lemma~\ref{lem:residue-four-track}.
\end{enumerate}
The choices of seed lengths and templates may depend on the start residue modulo $30030$.
\end{lemma}
\begin{proof}
The same certificate file contains the center seeds. For each choice of $t_0$ there are ten groups in part 1, eighteen in part 2, forty-five in part 3 and twenty-seven in part 4, where each group in parts 2--4 is additionally indexed by $a\bmod3$. There are $200$ groups altogether. A group may contain several permitted seed-length profiles; the assertion is that their union covers the entire required class of starts. For each profile the odd list begins with the center and then lists the successive original vertices of the four arms, in their indicated order. The even list gives the triangle third vertices in the corresponding tree-edge order. For $t_0=1$ the last even entry is the plain leaf; for $t_0=3$ the last odd entry is the second plain-path vertex from the center and the last two even entries are the first and third plain-path vertices. The checker constructs the entire graph, verifies the full offset bijection and every edge gcd mask, the required terminal and minimum-leaf positions, and the allowed seed-length inequalities. In parts 2--4 it checks the congruence of $b=a+2(r+s+u+v)+t_0+1$ for the actual seed lengths, and in parts 3 and 4 the applicable certified state relation at $b\bmod210$. It verifies that the union of the valid masks is the whole required even-start class modulo $30030$, with no exception. This proves each existence statement for all integer starts, because all prime divisors of edge differences are in that period and the state period $210$ divides it.
\end{proof}

\begin{theorem}[Complete classification at the center of a four-leg spider]\label{thm:four-arm-center-complete}
For every choice of positive integers $r,s,u,v,t$,
\[
 E(r,s,u,v;t)\text{ is uniformly prime}\quad\Longleftrightarrow\quad
 t\text{ is odd}.
\]
For every positive case $4\le\tau(E(r,s,u,v;t))\le30030$.
\end{theorem}
\begin{proof}
The independence criterion excludes even $t$. Interchange the four arms to obtain $r\le s\le u\le v$. If $r=1$, Theorem~\ref{thm:four-leaf-triangular-roots} applies to the center. Otherwise take an even start by reflection. For $t=1$ use $t_0=1$, and for $t\ge3$ odd take $t_0=3$ on the final subinterval starting $t-3$ labels later; the certified minimum plain leaf will permit the missing labels to be prepended. In the following constructions denote the actual seed start by $a$.

If $u\le4$, use part 1 of Lemma~\ref{lem:four-track-center-seeds}, then add $v-v_0$ consecutive triangles to its fourth terminal. If $s\le4<u$, use part 2. The two remaining lengths $X=u-u_0$ and $Y=v-v_0$ satisfy $1\le X\le Y$ and $Y\ge3$, so Lemma~\ref{lem:two-track-short-exit} applies.

If $r\le6$ and $s\ge5$, choose $s_0\in\{5,6,7\}$ congruent to $s$ modulo three. Then $s_0\le s$. Part 3 supplies a seed having the correct state of the last three terminals. Grow those three tracks by $(s-s_0)/3$ equal three-track blocks and retire the second arm. The two remaining lengths
\[
 X=u-s+s_0-u_0,\qquad Y=v-s+s_0-v_0
\]
satisfy $1\le X\le Y$ and $Y\ge3$. Finish by the two-track exit.

Finally let $r\ge7$. Take $r_0\in\{7,8,9\}$ congruent to $r$ modulo three and $s_0\in\{4,5,6\}$ congruent to $s-r+r_0$ modulo three. Use part 4. Since $s-r+r_0\ge7$ and has the residue $s_0$, it is at least $s_0+3$; in particular $S\le s-r+r_0$. The needed four increments are
\[
 (L_1,L_2,L_3,L_4)=(r-r_0,s-S,u-u_0,v-v_0).
\]
The first two are nonnegative multiples of three with $L_1\le L_2$. The size inequalities in the seed imply $L_3-L_2\ge1$, $L_4-L_2\ge3$, and $L_3\le L_4$. Thus every initial length fits and Theorem~\ref{thm:four-track-retirement} completes the four arms. These cases exhaust the sorted profiles.

For $t\ge3$ append the $t-3$ preceding consecutive labels to the minimum plain leaf along the rest of the plain path. All constructions use exactly their new intervals and retain any already assigned edges. They are periodic in the start modulo $30030$, including reflected intervals, giving the template upper bound; Proposition~\ref{prop:triangular-branch-template-lower} gives the lower bound.
\end{proof}

\begin{corollary}[One degree-eight branch with a central terminal path]\label{cor:triangular-cactus-degree-eight-center}
Let $H$ be a connected cactus with all blocks triangles, having one vertex $z$ of degree eight and every other vertex of degree at most four. Attach a positive-length terminal path at $z$ to form $G$. Then
\[
 G\text{ is uniformly prime}\quad\Longleftrightarrow\quad
 \alpha(G)\ge\left\lceil |V(G)|/2\right\rceil.
\]
There is no bound on the number of triangular blocks.
\end{corollary}
\begin{proof}
Uniform primality implies the independence condition. Conversely, if the condition holds, the triangle-block independence bound forces the terminal path to have odd length. Shorten this path to one edge, changing order and independence number by twice the same integer and that integer, respectively. The reduced graph remains independence-admissible. By the structural part of Corollary~\ref{cor:triangular-cactus-degree-four}, the triangular core is the triangular expansion of a tree with attachment at an original vertex. In that expansion the degree of an original vertex is twice its tree degree, and each added vertex has degree two. The base tree therefore has exactly one degree-four vertex and no degree-three vertex, with the attachment at its center. Theorem~\ref{thm:four-arm-center-complete} applies to every original odd terminal-path length.
\end{proof}

The four-terminal state does not require the two older offsets to be consecutive, and its second offset is specifically chosen to permit reduction to the existing three-track state. This resolves all lengths when the plain path attaches to the degree-four vertex itself, complementing the leaf-root and selected exterior-root results. The remaining exterior interior roots of the four-leg spider are covered by Theorem~\ref{thm:four-spider-triangular-all-roots}; the two-degree-three-vertex topology is treated in the following subsections.

\subsection{A two-to-four opening and every root of a four-leg spider}

We consider two configurations with four variable arms. In configuration $O$, a completely labeled interval has maximum $a-1$, with specified distinct odd vertices of labels $a-3,a-1$, where $a$ is even and $a\equiv1\pmod3$. From the first vertex grow a stem of two triangles to a new vertex $z$. One variable arm, with distinguished index $j\in\{1,2,3,4\}$, leaves the second old vertex; the other three leave $z$. In configuration $J$, begin at a new root $w$, from which a stem of one triangle leads to $z$. The distinguished arm leaves $w$ and the other three leave $z$. A plain terminal path is attached at $w$. In both configurations let the four variable lengths in the indicated order be $r,s,u,v$. The old labeling in $O$ must be retained, and the new interval begins with the even label $a$.

\begin{lemma}[Finite four-arm opening and adjacent-root seeds]\label{lem:four-opening-seeds}
The following finite seeds are available for $O$ and $J$, with all original vertices odd, with differences supported on the primes at most thirteen, and with next unused label $b$.
\begin{enumerate}
\item[0.] For $1\le r\le s\le u\le v\le4$, use the exact lengths $(r,s,u,v)$, without a terminal constraint. Among indices of an equal length take its first index as $j$.
\item[1.] For $1\le r\le s\le u\le4$, use lengths $(r,s,u,v_0)$ for some $1\le v_0\le5$, with fourth terminal $b-1$. The distinguished index is one of the first indices of the equal lengths in $(r,s,u,5)$.
\item[2.] For $1\le r\le s\le4$, use lengths $(r,s,u_0,v_0)$ with $1\le v_0\le\min(u_0,2)$ and $u_0\le4$. Here $b\equiv1\pmod3$ and the last two terminals are $b-3,b-1$. If $r=s$, omit index two; all other indices are permitted.
\item[3.] For $1\le r\le6$, $s_0\in\{5,6,7\}$, and any distinguished index, use lengths $(r,s_0,u_0,v_0)$ with
\[
 1\le v_0\le u_0\le s_0-1,\qquad v_0\le s_0-3.
\]
Here $b\equiv1\pmod3$ and the last three terminals are in the three-track entry state of Lemma~\ref{lem:residue-three-track}.
\item[4.] For $r_0\in\{7,8,9\}$, $s_0\in\{4,5,6\}$, and any distinguished index, use lengths $(r_0,S,u_0,v_0)$, where $S=s_0$ or $s_0+3$ and
\[
 1\le v_0\le u_0\le S-1,\qquad v_0\le S-3.
\]
Here $b\equiv1\pmod3$ and the four terminals are in the four-track state of Lemma~\ref{lem:residue-four-track}.
\end{enumerate}
In configuration $O$ all these statements hold on every permitted start $a$ and there is no plain path. In configuration $J$, take a plain path of length $t_0=1$ or $3$. For $t_0=3$ the plain leaf is at the minimum $a$, except in groups of part 4 with $a\equiv0\pmod3$ and in the group of part 3 with $(r,s_0,j)=(1,7,1)$ and $a\equiv0\pmod3$. In those groups a three-edge plain path with unrestricted leaf is available instead. The same exceptional groups also have seeds with a five-edge plain path, minimum plain leaf, and even start $a\equiv1\pmod3$.
\end{lemma}
\begin{proof}
The certificate file \texttt{four\_opening\_triangle\_templates.json} contains the finite seeds. For $O$, the five parts have respectively $80,60,36,72,36$ groups, totaling $284$. For $J$, for each $t_0=1,3$ there are respectively $80,60,108,216,108$ groups before the exceptions, since parts 2--4 are split by the even start's residue modulo three. The $37$ exceptional minimum-leaf groups for $t_0=3$ are replaced by $37$ free-leaf three-edge groups and $37$ minimum-leaf five-edge groups. This gives $1181$ groups for $J$.

For $O$ list the two old vertices first in the odd list, then the successive stem vertices, and then the four arms in order, starting arm $j$ at the second old vertex and the others at the stem end. For $J$ list the new root first, followed by its stem vertex and the four arms. The even list gives the third vertices of all triangles in the corresponding tree-edge order. For the plain path, append its odd vertices (other than the root) to the odd list in order from the root, and append its even vertices to the even list in that order. The certificate records the unrestricted three-edge tail by the signed length $-3$; its actual length is three.

The independent checker \texttt{verify\_four\_opening.py} reconstructs all shapes, checks the full new offset permutations, the old offsets in $O$, the specified output terminals and minimum leaf where required, the edge gcd masks and prime support. In parts 2--4 it checks the boundary congruence, and in parts 3,4 the appropriate certified entry relation at $b\bmod210$. The actual boundary is $a+2(2+r+s+u+v)$ for $O$ and $a+2(1+r+s+u+v)+t_0+1$ for $J$. The checker tests the allowed length inequalities for every profile and verifies that the union of valid masks in each group covers its entire required even-start class modulo $30030$. The state periods divide $30030$. Thus the mask test proves each statement for every integer start in its class; the seed lengths may depend on that residue. The restrictions on $j$ in the first three parts omit only interchangeable arms of equal desired length.
\end{proof}

\begin{theorem}[Universal two-to-four branching extension and adjacent roots]\label{thm:arbitrary-two-four-opening}
Configuration $O$ admits a coprime extension for arbitrary positive lengths of the four arms, independently of their ratios, assigning exactly the next two labels per new triangle and retaining the previous labeling.

For configuration $J$, with arbitrary positive arm lengths and an arbitrary positive terminal-path length $t$, the resulting graph is uniformly prime if and only if $t$ is odd. In the positive cases $4\le\tau\le30030$. All introduced differences in both constructions have prime support among $2,3,5,7,11,13$.
\end{theorem}
\begin{proof}
Sort the desired lengths as $r\le s\le u\le v$ and designate the first index of an equal length when that is the distinguished outward arm. First use a seed with the required plain-path length $t_0$ in $J$ (its choice for general odd $t$ is given below). If $v\le4$, part 0 of Lemma~\ref{lem:four-opening-seeds} finishes the graph. If $u\le4<v$, use part 1 and grow the last arm consecutively from its largest odd terminal to length $v$. The seed length is at most five, so fits. If $s\le4<u$, use part 2; the last two remaining lengths $X=u-u_0$ and $Y=v-v_0$ satisfy $1\le X\le Y$ and $Y\ge3$, and are completed by Lemma~\ref{lem:two-track-short-exit}.

If $r\le6$ and $s\ge5$, choose $s_0\in\{5,6,7\}$ congruent to $s$ modulo three. Then $s_0\le s$. The part 3 seed has a three-track state. Grow its last three tracks by $(s-s_0)/3$ equal three-track blocks and retire the second arm. The remaining lengths satisfy
\[
 1\le X=u-s+s_0-u_0\le Y=v-s+s_0-v_0,\qquad Y\ge3.
\]
Finish by the two-track exit. If $r\ge7$, choose $r_0\in\{7,8,9\}$ congruent to $r$ and $s_0\in\{4,5,6\}$ congruent to $s-r+r_0$ modulo three. In part 4, $S\le s_0+3\le s-r+r_0$ by the residue and size of the latter integer. The needed increments
\[
 (L_1,L_2,L_3,L_4)=(r-r_0,s-S,u-u_0,v-v_0)
\]
satisfy $0\le L_1\le L_2\le L_3\le L_4$, with $L_1,L_2$ divisible by three; $L_3-L_2\ge1$ and $L_4-L_2\ge3$. Theorem~\ref{thm:four-track-retirement} applies. In particular all seed lengths fit and all cases are exhausted. The attachments are at the original designated vertices because their port order is kept throughout the construction. This completes $O$.

For $J$ necessity follows from the independence bound. Let $t$ be odd and reflect if necessary to take an even full start $a_*$. For $t=1$ take $t_0=1$ at $a_*$. For $t\ge3$ the provisional three-edge seed starts at $a=a_*+t-3$. Determine the group from the sorted desired lengths as just described. If that group is not exceptional in Lemma~\ref{lem:four-opening-seeds}, use the minimum-leaf three-edge seed and prepend the $t-3$ earlier labels along the rest of the plain path. If it is exceptional and $t=3$, use the free-leaf three-edge seed on the full interval, with no prepending. If it is exceptional and $t\ge5$, take instead the five-edge seed starting at $a-2\equiv1\pmod3$ and, after completion, prepend $t-5$ preceding labels to its minimum leaf. All shifts are even; the plain leaf constraints are preserved by every triangular extension. This covers each odd $t$ on every start. Every added edge has the stated prime support; all choices can be fixed by the start modulo $30030$, including reflection. The lower bound on $\tau$ follows from Proposition~\ref{prop:triangular-branch-template-lower}.
\end{proof}

\begin{lemma}[Three-arm completions for the short exceptional cores]\label{lem:four-spider-short-exception}
The following constructions with three arbitrary positive-length triangular arms at a new branch are possible, with edge differences supported on the primes at most thirteen.
\begin{enumerate}
\item From a specified odd maximum $a-1$ of a previously labeled interval, take one stem triangle and then the three arms, using exactly the next two labels per triangle, if $a\equiv0\pmod3$.
\item Begin at a new root with an outward arm of length $q=1$ or $2$, a plain path of length $t_0=1$ or $3$, and a stem of two triangles to the branch. On every even-start interval the three branch arms can be completed, with the minimum plain leaf when $t_0=3$.
\end{enumerate}
\end{lemma}
\begin{proof}
Write the sorted branch-arm lengths as $r\le s\le u$. The same certificate has the following three-variable seed groups for each of the two forms, with all original vertices odd. For $r\le s\le u\le4$ use the full lengths without a terminal constraint. For $r\le s\le4$ and $u\ge5$ use a seed $(r,s,u_0)$ with $1\le u_0\le5$ and its last terminal at the odd maximum. For $1\le r\le4$ and $s\ge5$ use a seed $(r,s_0,u_0)$ with $1\le u_0\le\min(s_0,2)$ and $s_0\le4$, boundary $b\equiv1\pmod3$, and final two terminals $b-3,b-1$. For $r\ge5$ choose $r_0\in\{5,6,7\}$ congruent to $r$ modulo three; there is a seed $(r_0,s_0,u_0)$ with $1\le u_0\le s_0\le r_0-1$ and $u_0\le r_0-3$, boundary $b\equiv1\pmod3$, and a three-track state. The seed's odd list gives the old vertex or new root, then the stem, the fixed outward arm if present, and the three variable arms; the even list follows the tree-edge order and the plain-path conventions of Lemma~\ref{lem:four-opening-seeds}. There are $37$ groups for part 1 (twenty small, ten one-port, four two-port and three three-port groups) and $204$ for part 2 (fifty-one per fixed $q,t_0$). The same checker verifies their allowed lengths, all edge difference and gcd masks, final ports and required leaf position, and entire residue coverage.

In the first two size regimes the seeds finish directly or by consecutive triangles. The third leaves $1\le s-s_0\le u-u_0$ and $u-u_0\ge3$, so the two-track exit applies. In the fourth regime use $(r-r_0)/3$ equal three-track blocks, retire the first arm and finish with the two-track exit, since
\[
 1\le s-r+r_0-s_0\le u-r+r_0-u_0,\qquad u-r+r_0-u_0\ge3.
\]
All added intervals are disjoint; the old labeling and any plain path are unchanged. This establishes both forms without a length restriction on the branch arms.
\end{proof}

\newpage
\begin{theorem}[Complete classification for every root of a four-leg spider]\label{thm:four-spider-triangular-all-roots}
Let $T$ be a tree with exactly one vertex of degree four, every other vertex having degree at most two. For every original vertex $w$ of $T$ and every positive length $t$,
\[
 H(T,w;t)\text{ is uniformly prime}\quad\Longleftrightarrow\quad
 t\text{ is odd}.
\]
In every positive case $4\le\tau(H(T,w;t))\le30030$.
\end{theorem}
\begin{proof}
The independence bound supplies necessity. For odd $t$ use the center-root theorem (Theorem~\ref{thm:four-arm-center-complete}) when $w$ is the center, and Theorem~\ref{thm:four-leaf-triangular-roots} for leaf roots. Otherwise $w$ lies on an exterior arm, at distance $d\ge1$ from the branch and $q\ge1$ from its leaf. If $d=1$, the adjacent-root part of Theorem~\ref{thm:arbitrary-two-four-opening} applies. If $d\ge q+2$, the earlier exterior-root case of Theorem~\ref{thm:four-leaf-triangular-roots} applies. The residual domain is
\[
 d\ge2,\qquad q\ge d-1.
\]
Take an even full start by reflection. As in Theorem~\ref{thm:complete-single-branch-expansion}, first use $t_0=1$ when $t=1$, otherwise $t_0=3$ on the final subinterval, and prepend $t-3$ labels at the minimum plain leaf at the end. Write $a$ for the seed start, and $p=d-2$.

For $p\ge5$ use the prefix of Lemma~\ref{lem:single-branch-prefixes} with $p_0=5,6,7$ congruent to $p$ modulo three and its specified $s_0\le3$. After $(p-p_0)/3$ equal two-track blocks the stem prefix has length $p$, the outward prefix $q_0=s_0+p-p_0\le p-2<q$, and the two terminals are $b-3,b-1$, $b\equiv1\pmod3$. For smaller $p$, use the indicated prefix directly if $q_0=s_0\le q$. If $q_0<q$, apply the two-to-four opening of Theorem~\ref{thm:arbitrary-two-four-opening} to grow the remaining two stem triangles, the three branch arms, and the outward increment $q-q_0$.

If $q_0=q$, append the triangle with labels $b-3,b,b+1$ at the first terminal. Its differences three, four and one are coprime because $b\equiv1\pmod3$. The new maximum $b+1$ is one stem triangle before the branch, and $b+2\equiv0\pmod3$. Part 1 of Lemma~\ref{lem:four-spider-short-exception} finishes the stem and three branch arms.

If $q_0>q$, the finite exception list is exactly the same as in the proof of Theorem~\ref{thm:complete-single-branch-expansion}: $(d,q)=(2,1),(2,2)$, or the nine pairs of part 2 of Lemma~\ref{lem:single-branch-prefixes}. For the latter nine pairs take that one-port prefix with the outward arm completed and two stem triangles remaining. Corollary~\ref{cor:four-leaf-local-graft} extends from this odd maximum with the two stem triangles and all three branch arms. For $d=2$, $q=1,2$, use the direct core of part 2 of Lemma~\ref{lem:four-spider-short-exception}. Thus every remaining pair $(d,q)$ is accounted for. Each labeling preserves the plain path and its certified minimum leaf when needed, and every choice is periodic in the start modulo $30030$. The lower bound follows from Proposition~\ref{prop:triangular-branch-template-lower}.
\end{proof}

\begin{corollary}[Triangular cactus cores with at most one branch of degree six or eight]\label{cor:triangular-cactus-one-branch-eight}
Let $H$ be the one-vertex graph or a connected cactus all of whose blocks are triangles. Suppose $\Delta(H)\le8$ and at most one vertex of $H$ has degree greater than four. Attach a single positive-length terminal path at any vertex of $H$, forming $G$. Then
\[
 G\text{ is uniformly prime}\quad\Longleftrightarrow\quad
 \alpha(G)\ge\left\lceil |V(G)|/2\right\rceil .
\]
The number of blocks, the attachment position and the terminal length are unrestricted.
\end{corollary}
\begin{proof}
Use the admissible-core reduction in the proof of Corollary~\ref{cor:triangular-cactus-degree-five}: a trivial core gives a path, and otherwise an admissible graph is the triangular expansion of a rooted tree with its original odd terminal length. The base tree is a path or has one branch of degree three or four; apply Theorems~\ref{thm:complete-single-branch-expansion} and~\ref{thm:four-spider-triangular-all-roots}. The independence inequality is necessary in every uniformly prime graph.
\end{proof}

The four-leg spider topology is thus completely settled. The opening has two distinct old attachment vertices and is local to their labels and the reserved stem length, so it may also be used when several branches already lie in the labeled portion. The four-leaf topology with two degree-three branching vertices and arbitrary root placements remains a distinct problem.

\subsection{A three-to-four opening and roots at either of two branches}

Let $T$ be a tree having two vertices $z,z'$ of degree three and no vertex of higher degree. The connector between them has length $c\ge1$; two exterior arms of lengths $A,B\ge1$ start at $z$, and two of lengths $r,s\ge1$ start at $z'$. We attach the plain terminal path at $z$. The long connector is treated by completing a shorter exterior arm before the second branch when possible. When the connector itself reaches its length first, all three preceding tracks may still be active, necessitating a new opening.

For this purpose consider the following two configurations. In $P$, a previously labeled complete interval has maximum $a-1$, with three distinct specified terminals at $a+q(a),a-3,a-1$, where $a$ is even, $a\equiv1\pmod3$ and $q(a)$ is the recurrent offset of Lemma~\ref{lem:residue-three-track}. From the first terminal take a stem of two triangles, splitting its end into two arms; grow one arm from each of the other two old terminals. In $D_c$, start at a new root $z$ with a plain path and a connector of $c$ triangles to $z'$, with two arms from each branch. In each configuration four variable-arm lengths are arranged as $R\le S\le U\le V$. A marked pair of indices specifies the arms from the old second and third terminals in $P$ (in index order), or from $z$ in $D_c$. The two unmarked arms start at the new branch. In $P$ we thus order the two continued old arms by their desired lengths, the shorter at $a-3$. For equal lengths put the marked indices first within each group of equal desired lengths.

\begin{lemma}[Finite seeds for a second-branch opening and short connectors]\label{lem:second-branch-seeds}
For configuration $P$ on the stated recurrent input, or configuration $D_c$ with $1\le c\le5$ and both desired marked lengths at least two, the following seed groups exist. Every new original vertex is odd-labeled, all edge differences are supported on $2,3,5,7,11,13$, and $b$ denotes the next unused label.
\begin{enumerate}
\item[0.] For $1\le R\le S\le U\le V\le4$, use the exact lengths, without an output terminal constraint.
\item[1.] For $1\le R\le S\le U\le4$ and $V\ge5$, use $(R,S,U,V_0)$ with $1\le V_0\le5$, and fourth terminal $b-1$.
\item[2.] For $1\le R\le S\le4<U$, use $(R,S,U_0,V_0)$ with $1\le V_0\le\min(U_0,2)$, $U_0\le4$, boundary $b\equiv1\pmod3$, and last two terminals $b-3,b-1$.
\item[3.] For $1\le R\le6$, $S\ge5$, put $S_0\in\{5,6,7\}$ congruent to $S$ modulo three. Use $(R,S_0,U_0,V_0)$ with $1\le V_0\le U_0\le S_0-1$, $V_0\le S_0-3$, boundary $b\equiv1\pmod3$ and last three terminals in the entry relation of Lemma~\ref{lem:residue-three-track}.
\item[4.] For $R\ge7$, let $R_0\in\{7,8,9\}$ be congruent to $R$ and $S_0\in\{4,5,6\}$ congruent to $S-R+R_0$ modulo three. Use $(R_0,S_1,U_0,V_0)$ with $S_1=S_0$ or $S_0+3$, $1\le V_0\le U_0\le S_1-1$, $V_0\le S_1-3$, boundary $b\equiv1\pmod3$ and four terminals in the state of Lemma~\ref{lem:residue-four-track}.
\end{enumerate}
In part 3 of $P$ only, for input $q(a)=-9$, marked indices $\{1,4\}$, $R=1$ and $S_0=6$, make the following replacement. If $S=6$ use a two-port seed $(1,6,U_0,V_0)$ with $1\le V_0\le U_0\le5$ and $V_0\le3$, with the same two-port boundary and geometry as part 2. If $S\ge9$, use $S_0=9$ in part 3. In $D_c$ take even start $a$ and plain-path length $t_0=1$ or $3$, with the minimum plain leaf in the latter case.
\end{lemma}
\begin{proof}
The certificate \texttt{double\_branch\_templates.jsonl.gz} contains the seed groups. In $P$ the two input offsets $-5,-9$ are considered separately, requiring only their respective recurrent input residues: $a\equiv184\pmod{210}$ for $-5$, and the other $a\equiv4\pmod6$ residues for $-9$. In $D_c$, the first two parts cover all even starts, and parts 2--4 are split by the start modulo three. The marked pairs are taken up to permutation of equal desired lengths in parts 0--2; in parts 3--4 all six marked pairs are allowed, subject to the requirement of marked desired lengths at least two in $D_c$. The latter requirement omits only groups where a fixed desired marked length is one.

The odd list starts with the three old terminals for $P$ or the root for $D_c$, followed by the stem or connector vertices and the four arms in their indicated order. The even offsets give triangle third vertices in that order. For $D_c$ append the plain-path odd vertices other than the root and its even vertices to the respective lists, in their order from the root. The independent checker \texttt{verify\_double\_branch.py} reconstructs the shapes and required groups, checks the full new offset permutations, old labels, leaf and output constraints, prime support and the edge gcd masks. Parts 2--4 require $b\equiv1\pmod3$ and the appropriate state, with $b=a+2(2+R+S+U+V)$ for $P$ and $b=a+2(c+R+S+U+V)+t_0+1$ for $D_c$ using the actual seed lengths. The union of the valid masks of the allowed length profiles covers the entire required residue class modulo $30030$ in each group. The state period divides that period, so every seed statement holds for all integer starts in the indicated class.
\end{proof}

\begin{theorem}[Ordered three-to-four branching extension]\label{thm:ordered-three-four-opening}
Configuration $P$ extends for arbitrary positive lengths of its four new arms, provided that the continued arm at $a-3$ is no longer than that at $a-1$. The previous labeling is unchanged, precisely the next two labels per new triangle are used, and the new differences have prime support among $2,3,5,7,11,13$.

Configuration $D_c$ for $1\le c\le5$ has such a labeling on every even-start interval for arbitrary positive exterior arm lengths with both marked lengths at least two, and $t_0=1,3$, retaining the minimum plain leaf for $t_0=3$.
\end{theorem}
\begin{proof}
As in Theorem~\ref{thm:arbitrary-two-four-opening}, order the four target lengths. The order of the marked pair is compatible with the prescribed old attachments in $P$. Use the appropriate seed of Lemma~\ref{lem:second-branch-seeds}. In parts 0 and 1 the entire graph is labeled directly or the last track is extended consecutively. In part 2 the two remaining lengths satisfy $1\le U-U_0\le V-V_0$ and $V-V_0\ge3$, so the two-track exit applies. The exceptional two-port seed with $S=6$ also has these inequalities, since $U\ge6$, $U_0\le5$, $V_0\le3$.

For $R\le6$ and $S\ge5$ use part 3 after the replacements, if any. Its representative $S_0\le S$ has $S-S_0$ divisible by three. Grow the last three arms equally by that amount, retire the second arm, and apply the two-track exit to
\[
 X=U-S+S_0-U_0,\qquad Y=V-S+S_0-V_0,
\]
which satisfy $1\le X\le Y$ and $Y\ge3$. The substituted $S_0=9$ has exactly the same size and congruence properties in its domain.

For $R\ge7$ use part 4. Since $S-R+R_0\ge7$ with residue $S_0$, both allowed $S_1$ fit beneath it. Thus the four increments $(R-R_0,S-S_1,U-U_0,V-V_0)$ are ordered nonnegative, the first two multiples of three, and the last two exceed the second by at least one and three, respectively. The four-track retirement theorem (Theorem~\ref{thm:four-track-retirement}) completes them. All labels are new except the designated attachments, and the leaf constraints are preserved in $D_c$.
\end{proof}

\begin{lemma}[Three-arm prefixes before a second branch]\label{lem:double-branch-prefixes}
Start on an even label $a$ with a new root, a plain path of length $t_0=1$ or $3$, and three triangular arms. The following prefixes exist, with support on primes at most thirteen and minimum plain leaf for $t_0=3$.
\begin{enumerate}
\item For $p_0\in\{4,5,6\}$, there are lengths $(p_0,S_0,U_0)$ with $1\le U_0\le S_0\le p_0$ whose three terminal labels are exactly the recurrent state $b+q(b),b-3,b-1$, with $b$ the next unused label, $b\equiv1\pmod3$.
\item For $2\le A\le4$, $p=4,5$, there are lengths $(A,p,B_0)$ with $1\le B_0\le p+1$, with last two terminals $b-3,b-1$, $b\equiv1\pmod3$.
\end{enumerate}
\end{lemma}
\begin{proof}
The same finite certificate contains $18$ groups for part 1 and $36$ for part 2, counting both plain-path lengths and every start residue modulo three. A group may choose any of the displayed length profiles with the required next-boundary congruence. The odd list follows the root and the three arms in order, and the even list follows their triangles, with the plain-path offsets appended as above. The independent checker verifies the edge masks, the permutations, the minimum plain leaf, and the prescribed output positions, including the specific recurrent value $q(b)$ (not merely membership in its entry relation) in part 1. Each group's exact mask union covers the entire required even-start class modulo $30030$. This proves the statements.
\end{proof}

\begin{theorem}[Complete classification at either branch of a four-leaf double fork]\label{thm:double-branch-root-complete}
Let $T$ have exactly two degree-three vertices and all other degrees at most two. If the plain terminal path of length $t\ge1$ is attached at either of its degree-three vertices $w$, then
\[
 H(T,w;t)\text{ is uniformly prime}\quad\Longleftrightarrow\quad t\text{ is odd}.
\]
There is no restriction on the connector length or the four exterior-arm lengths, and in positive cases $4\le\tau(H(T,w;t))\le30030$.
\end{theorem}
\begin{proof}
The independence bound excludes even $t$. For odd $t$ use reflection to take an even start. The root may be denoted by $z$, and the exterior lengths there by $A\le B$. If $A=1$, Theorem~\ref{thm:four-leaf-triangular-roots} already applies at $z$. Assume $A\ge2$. Take $t_0=1$ if $t=1$ and otherwise a minimum-leaf three-edge tail on the final subinterval starting $t-3$ labels later, to be prepended to at the end. Work first with this seed tail.

For $1\le c\le5$ use configuration $D_c$ of Theorem~\ref{thm:ordered-three-four-opening}. Henceforth $c\ge6$ and write $p=c-2\ge4$, reserving two connector triangles for the second branch. If $p\ge B$, the three-arm construction in the proof of Theorem~\ref{thm:complete-three-track-root} labels the arms of lengths $A,B,p$ at $z$, with connector terminal (the last, largest arm) at the odd maximum. Its two-track exit or consecutive continuation has exactly that output. Apply the stem-two fork extension of Theorem~\ref{thm:triangular-rooted-fork-extension} to the remaining two connector triangles and both exterior arms at $z'$. This preserves the minimum plain leaf when needed.

If $p<A$, choose $p_0\in\{4,5,6\}$ congruent to $p$ modulo three, so $p_0\le p$. Use part 1 of Lemma~\ref{lem:double-branch-prefixes}, then $(p-p_0)/3$ equal three-track blocks. The connector prefix now has length precisely $p$ and the two side prefixes have lengths $A_0=S_0+p-p_0$, $B_0=U_0+p-p_0$, with $B_0\le A_0\le p$. The two remaining side lengths obey
\[
 1\le A-A_0\le B-B_0.
\]
The connector is the first port of the recurrent state, the two sides the last two, so configuration $P$ of Theorem~\ref{thm:ordered-three-four-opening} applies. It supplies the remaining two connector triangles, the two new branch arms and both side increments.

It remains to treat $A\le p<B$. If $2\le A\le4$ and $p=4,5$, use part 2 of Lemma~\ref{lem:double-branch-prefixes}. The first side is complete, the connector prefix reaches $p$, and the remaining side has prefix length $B_0\le p+1\le B$. Otherwise use the initial seeds for $D_0$ in Lemma~\ref{lem:three-track-root-seeds}. First place the arm of length $A$ in the first position, the connector in the second and the other exterior arm in the third. When $A\le4$ and $p\ge6$, take its two-port seed, with first arm complete. When $A\ge5$, take the three-port seed with $R_0\in\{5,6,7\}$ congruent to $A$, grow all three arms by $A-R_0$ and retire the first. In both situations there are now two ports $b-3,b-1$, $b\equiv1\pmod3$, the connector and side respectively. Write their present lengths as $s_0+h,u_0+h$, where $h=0$ in the two-port case, $h=A-R_0$ in the three-port case, and the initial pair has $s_0\ge u_0$. The default pairs are $(1,1),(2,1),(2,2)$; the $D_0$ exceptional pair is $(3,1)$.

The needed additional connector length is
\[
 X=p-s_0-h.
\]
For $A\le4,p\ge6$ it is at least three. For $A\ge5$ it is at least two, and equality can occur only when $p=A$, $R_0=5$, $(s_0,u_0)=(3,1)$. If $X\ge3$ use the two-track blocks $(3,3),(4,2),(5,4)$ and their compositions in the proof of Lemma~\ref{lem:two-track-short-exit}, advancing the connector exactly $X$ and the other side by at most $X$ while retaining the two-port state. If $X=2$, use the block $(2,4)$, which preserves the state; the other side had length two less than the connector, so remains no longer than it after this block. Thus the connector is at $p$ and the side prefix is $B_0\le p<B$ in these cases.

We now have the connector port at $b-3$ and the side port at $b-1$, with $b\equiv1\pmod3$ and $B_0\le B$. If $B_0<B$, the two-to-three opening of Theorem~\ref{thm:arbitrary-two-three-transition} supplies the two remaining connector triangles, both new branch arms and the remaining side length $B-B_0$. If $B_0=B$, attach the triangle with labels $b-3,b,b+1$ to the lower port, valid because $b\equiv1\pmod3$. The new odd maximum is one triangle before $z'$ and the next boundary $b+2\equiv0\pmod3$. The stem-one case of Theorem~\ref{thm:triangular-rooted-fork-extension} now supplies the last connector triangle and both branch arms. This covers the equality case without leaving a side port active.

These mutually exclusive regimes exhaust $A,B,c$. All steps use exactly their new consecutive labels and preserve the plain tail. When $t\ge3$ prepend its $t-3$ earlier consecutive labels at the minimum plain leaf. Every construction is periodic in the start modulo $30030$, including reflection, so the upper bound follows. The branching lower bound is Proposition~\ref{prop:triangular-branch-template-lower}.
\end{proof}

\begin{corollary}[Triangular cacti with two degree-six core vertices and branch attachment]\label{cor:double-branch-cactus-root}
Let $H$ be a connected cactus all of whose blocks are triangles, with maximum degree at most six and exactly two vertices of degree six. Attach a positive-length plain terminal path at either degree-six vertex, forming $G$. Then
\[
 G\text{ is uniformly prime}\quad\Longleftrightarrow\quad
 \alpha(G)\ge\left\lceil |V(G)|/2\right\rceil.
\]
The number of blocks and all path lengths are unrestricted.
\end{corollary}
\begin{proof}
Use the admissible-core reduction in the proof of Corollary~\ref{cor:triangular-cactus-degree-five}: a trivial core gives a path, and otherwise an admissible graph is the triangular expansion of a rooted tree with its original odd terminal length. The tree has precisely two degree-three vertices, and the attachment root is one of them. Apply Theorem~\ref{thm:double-branch-root-complete}. The independence inequality is necessary in every uniformly prime graph.
\end{proof}

For the two-branch topology, no connector, arm or ratio restriction remains when the plain path attaches at either branching vertex. The following subsections treat connector-interior and exterior-interior roots, culminating in Corollary~\ref{cor:triangular-cactus-four-leaf-complete}. The ordered three-to-four opening is local to the recurrent three-terminal state, so it may be used after further previously labeled branches.

\subsection{Interior connector roots of four-leaf double forks}

We retain the notation $H(T,w;t)$ for a triangular expansion with one plain tail. Now $w$ lies strictly between the two degree-three vertices. We distinguish two ways of reaching the first branch. In configuration $F$, the preceding interval ends at $a-1$, with distinct ports $a-3,a-1$ and even boundary $a\equiv1\pmod3$. A stem of two triangles from the lower port reaches the first branch; a connector prefix grows from the upper port. In configuration $J$, a new root has a plain tail of length $t_0=1$ or $3$ and a stem of one triangle to the first branch; the connector prefix grows from the root. Either configuration has two exterior arms at the first branch. A three-arm prefix lists these two arms and the connector in a prescribed order, and the index $j=1,2,3$ specifies which one is the connector. The new odd and even offsets follow the stem, the listed arms and then the plain path if present. As before the input ports precede the new odd offsets; $b$ is the first unused label after the seed.

\begin{lemma}[Finite connector-prefix seeds]\label{lem:connector-prefix-seeds}
For either $F$ or $J$ on its stated input, the following prefixes exist, with support on primes at most thirteen and minimum plain leaf when $t_0=3$.
\begin{enumerate}
\item With $j=3$ and $1\le A\le B\le4$, lengths $(A,B,u)$ with $1\le u\le4$ have last terminal $b-1$.
\item With $j=2$ or $3$ and $1\le A\le4$, lengths $(A,s,u)$ with $1\le u\le\min(s,2)$, $s\le4$, have last two terminals $b-3,b-1$ and $b\equiv1\pmod3$.
\item With $j=2$ or $3$ and $R\in\{5,6,7\}$, lengths $(R,s,u)$ with $1\le u\le s\le R-1$, $u\le R-3$, have the three-track entry state at $b\equiv1\pmod3$. For $j=2$ require $s\le R-2$. The sole replacement is in $J$ with $t_0=3$, $a\equiv0\pmod3$, $j=2,R=5$: use the two-port seed $(5,s,u)$ with $1\le u\le\min(s,2)$, $s\le3$ if the target first arm is exactly five; otherwise use $R=8$ with the same three-port inequalities.
\item With $j=1$ and $p\in\{4,5,6\}$, there are lengths $(p,s,u)$ with $1\le u\le s\le p$, in the canonical state $b+q(b),b-3,b-1$ of Lemma~\ref{lem:residue-three-track}, $b\equiv1\pmod3$.
\item With $j=2$, $1\le A\le4$, $p=4,5$, lengths $(A,p,u)$ with $1\le u\le p+1$ have the last two terminals $b-3,b-1$, $b\equiv1\pmod3$.
\end{enumerate}
\end{lemma}
\begin{proof}
The finite certificate \texttt{connector\_interior\_templates.jsonl.gz} gives the allowed profiles for all these groups. For $F$ the total new order is $2(2+\sum L)$, for $J$ it is $2(1+\sum L)+t_0+1$, where $L$ is the seed length triple. The zero-, one-, two- and three-port constraints mean respectively no prescribed output, maximum, the last two output labels as stated, and the three-track entry relation; part 4 requires the specific recurrent offset, not just membership in the relation. The independent checker \texttt{verify\_connector\_interior.py} reconstructs all required groups, verifies offset permutations and input/output positions, checks every edge difference for the smooth support and computes the exact union of gcd masks modulo $30030$. The even inputs in $F$ lie in the single class $a\equiv1\pmod3$; those in $J$ are unrestricted for one-port groups, split by $a\bmod3$ otherwise. The indicated replacement covers exactly the omitted group in part 3. All the mask unions cover their required classes. No inference is made from a failed search.
\end{proof}

\begin{lemma}[Short connector cores and flexible initial prefixes]\label{lem:connector-short-cores}
In $F$ let the total remaining stem from the upper port to the second branch have length $c\in\{1,\ldots,5\}$. The two exterior arms from each branch can have arbitrary positive lengths. Then the configuration has a complete extension with the stated prime support.

For a new root with connector distances $d\le e$ to the two branches, $t_0=1,3$, assume $d=1,e\le5$, or $2\le d\le6$ and $e\le s_0$ in row $p=d-2$ of the prefix table of Lemma~\ref{lem:single-branch-prefixes}. The following alternative holds. Either an initial two-port chain with lengths $(p,q)$ exists with $(p,q)=(d-2,q)$, $d\ge2,0\le q<e$, or $(p,q)=(e-2,q)$, $e\ge2,0\le q<d$, with distinct terminals $b-3,b-1$, $b\equiv1\pmod3$; or there is a complete labeling of the whole double-fork core for all four exterior lengths. In all cases a three-edge plain tail has its leaf at the minimum.
\end{lemma}
\begin{proof}
First consider $F$. Sort the four positive lengths as $R\le S\le U\le V$, marking the pair originating at the second branch. In the finite local core use the five seed regimes 0--4 of Lemma~\ref{lem:second-branch-seeds}, with the same length inequalities and output requirements but the two input terminals and stems of lengths $2,c$. All groups of types 0--3 exist except three type-0 groups when $c=5$: $(2,4,4,4)$ or $(3,3,4,4)$ with the first two indices marked, and $(3,3,4,4)$ with the last two marked. For type 4 use the core groups for $c=1,2$. For $c\ge3$, $R\ge7$, instead use a three-arm prefix in $F$ with connector prefix $p=c-2$, and side prefixes $1\le u\le s\le6$, in the canonical state $b+q(b),b-3,b-1$. Both first-branch side increments are positive and ordered, so Theorem~\ref{thm:ordered-three-four-opening} finishes the remaining two connector triangles and all arms. The three omitted type-0 groups have first-branch exterior lengths either $(4,4)$ or $(3,3)$. For $(4,4)$ the certified connector-first prefix $(3,s,u)$ with $u\le s\le3$ gives the same ordered opening. For $(3,3)$ the certified prefix $(3,3,3)$ has the connector terminal at the maximum; use the stem-two fork extension of Theorem~\ref{thm:triangular-rooted-fork-extension}. The ordinary core groups complete by the identical retirement argument of Theorem~\ref{thm:ordered-three-four-opening} (without the exceptional $P$ group): complete consecutive or two-port increments in parts 1--2, grow the last three equally in part 3, and retire the four tracks successively in part 4.

For the new root it suffices here to consider $d=1,e\le5$, or $2\le d\le6$ with $e\le s_0$ for row $p=d-2$ in the table of Lemma~\ref{lem:single-branch-prefixes}, at the prescribed $a\bmod3$ and $t_0$. In each such class test the finite list of nonnegative two-arm lengths in the statement with $p+q>0$ and $a+2(p+q)+t_0+1\equiv1\pmod3$. The common root and a zero-length arm terminal coincide, so the condition $p+q>0$ is essential. The certificate need not cover the full class by these prefixes. Compute their exact union of valid residue masks and retain its complement as the required inputs for the direct core. At these inputs start at the new root, take two stems of lengths $d,e$ and the four ordered exterior arms, the marked pair at the second stem. Use precisely the seed regimes 0--3 above and type 4 for $d=e=1$. For $d=e$ the stems can be exchanged, so it suffices to use marked pairs up to complement and permutation of equal target lengths. For $e\ge2$, $R\ge7$, use instead the certified three-arm prefix with stem $d$, connector prefix $p=e-2$ (possibly zero), and side prefixes $1\le u\le s\le6$ at the branch reached by that stem, with connector first in the canonical three-track state. Again both side increments are positive and ordered; the ordered opening completes the second branch. The prescribed input subset for each of these seeds is exactly the complementary mask, intersected with the input class when an output boundary congruence is required.

For all the groups in this proof the same finite certificate and independent checker verify the new offset permutations, the stem and arm edges, the prescribed output geometry and the complete required mask coverage. For the direct cores the new order is $2(d+e+\sum L)+t_0+1$; for the local cores it is $2(2+c+\sum L)$. For equal stems and equal fixed lengths, exchange of the stems and permutation of arms of equal target length preserve the shape and the continuation lengths. The short three-arm prefixes have new order $2(2+\sum L)$ for $F$ and $2(d+\sum L)+t_0+1$ for a new root. All finite cases are derived from the prefix table and the five retirement regimes, and the checker recomputes the complements from the actual edge masks, not a search log. The arbitrary length extensions preserve the plain-tail constraint and use exactly the successive new labels. This proves the asserted alternative in the finite exceptional regimes and the local extension for every $c\le5$.
\end{proof}

\begin{theorem}[Two-branch completion with a reserved connector]\label{thm:reserved-connector-completion}
Configuration $F$ extends with arbitrary positive remaining connector length $c$ from the upper port to the second branch and arbitrary positive exterior lengths $A,B,r,s$ at the two branches. Configuration $J$ has such a labeling for $c\ge6$ measured from its root. The previous labeling, when present, is unchanged, precisely the next two labels per new triangle are used (together with the root and plain-path labels in $J$), and all new edge differences have prime support at most thirteen. The minimum plain leaf of a three-edge tail is retained.
\end{theorem}
\begin{proof}
For $F$ with $c\le5$ use Lemma~\ref{lem:connector-short-cores}. Henceforth $p=c-2\ge4$ and suppose $A\le B$. Two connector triangles are reserved for the second branch.

If $p\ge B$, put the connector last. For $B\le4$ use part 1 of Lemma~\ref{lem:connector-prefix-seeds}, then extend its maximum to length $p$. For $A\le4<B$ use part 2 and the two-track exit: the remaining lengths are $B-s,p-u$, positive and ordered, with the latter at least three. For $A\ge5$ use part 3 with $R\in\{5,6,7\}$ congruent to $A$, grow all three tracks by $h=A-R$, retire the first, and exit the two tracks of remaining lengths $B-s-h,p-u-h$, again positive and ordered with the latter at least three. In each case the connector is at the maximum, where the stem-two fork extension supplies the remaining two connector triangles and both new arms.

If $p<A$, put the connector first. Take part 4 with $p_0\in\{4,5,6\}$ congruent to $p$, and grow the three tracks equally by $p-p_0$. The side prefixes $s+p-p_0,u+p-p_0$ are at most $p$ and the first is no shorter than the second. The two remaining side lengths are positive and ordered. Theorem~\ref{thm:ordered-three-four-opening} applies at the canonical state, with the connector first, and completes all four increments.

Finally suppose $A\le p<B$. If $A\le4$ and $p=4,5$ use part 5, giving an exact connector prefix $p$ and other side prefix $B_0\le p+1\le B$. Otherwise use part 2 when $A\le4$, or part 3 with the first target $A$, including its replacement if required. Grow all three tracks by $h=A-R$ in the three-port case and retire the completed first arm; in the two-port case put $h=0$. The connector and other side now have lengths $s+h,u+h$ at $b-3,b-1$. The remaining distance $X=p-s-h\ge2$. In fact the two-port bounds give this inequality when $p\ge6$, including the replacement with $A=5$ even when $p=5$; the three-port bounds give it because $s\le R-2$.

If $X\ge3$, the preserving blocks $(3,3),(4,2),(5,4)$ and their compositions in Lemma~\ref{lem:two-track-short-exit} advance the connector by exactly $X$ and the remaining side by at most $X$. If $X=2$, use the preserving block $(2,4)$. In this case $s-u\ge1$: in the ordinary two-port case necessarily $p=6,s=4,u\le2$; in the exceptional two-port case $p=5,s=3,u\le2$; in the three-port case necessarily $p=A,s=R-2,u\le R-3$. Hence after the block the side prefix $B_0$ is at most $p+1\le B$. In all cases the connector prefix reaches $p$ at the lower port. If $B_0<B$, use Theorem~\ref{thm:arbitrary-two-three-transition} for the remaining side and the two new branch arms. If $B_0=B$, attach the triangle $b-3,b,b+1$, valid since $b\equiv1\pmod3$, then use the stem-one fork extension at the new maximum and next boundary $b+2\equiv0\pmod3$. Each step uses the required consecutive labels and leaves all completed paths unchanged.
\end{proof}

\begin{theorem}[Complete classification at every interior connector root of a double fork]\label{thm:double-branch-connector-complete}
Let $T$ be a tree with exactly two vertices of degree three and no larger degree, and let $w$ be any original vertex strictly inside the path joining these two vertices. For every positive integer $t$,
\[
 H(T,w;t)\text{ is uniformly prime}\quad\Longleftrightarrow\quad t\text{ is odd}.
\]
In the positive cases $4\le\tau(H(T,w;t))\le30030$, with no restriction on any of the six path lengths of the rooted tree.
\end{theorem}
\begin{proof}
The independence bound excludes even $t$. For odd $t$ take an even start by reflection. Use $t_0=1$ if $t=1$ and otherwise $t_0=3$ on the interval beginning $t-3$ labels later, with its minimum plain leaf. Let the distances from $w$ to the branches be $d\le e$. When $d=1,e\ge6$, configuration $J$ of Theorem~\ref{thm:reserved-connector-completion} applies immediately.

For $d\ge2$ put $p=d-2$. When $p\ge5$, take $p_0\in\{5,6,7\}$ congruent to $p$ in the prefix table of Lemma~\ref{lem:single-branch-prefixes} and append equal two-track blocks to reach length $p$ on the first arm. The second arm then has length $q_0=s_0+p-p_0\le p-2<e$, since $s_0\le3$. Both ports retain the required state. For $p\le4$, the prefix table itself provides the same state whenever its second length $q_0<e$. In either instance the first port is two triangles before the first branch, and the second has positive remaining distance $e-q_0$ to the other branch. Use configuration $F$ of Theorem~\ref{thm:reserved-connector-completion}.

The only cases not covered are $d=1,e\le5$, and $d\ge2,p\le4,q_0\ge e$. They are exactly the finite distance regimes of Lemma~\ref{lem:connector-short-cores}. A flexible prefix, when supplied, leads to $F$ in its chosen orientation, since the second remaining stem is positive. Otherwise the direct core and its arbitrary-length completion in that lemma supply the labeling. The two branches may be interchanged without changing the rooted tree. These cases exhaust all positive $d,e$.

Prepend the $t-3$ earlier consecutive labels at the minimum leaf when $t\ge3$. Every construction has support among primes at most thirteen; its choices depend only on the even start modulo $30030$, as do the recurrent states. Reflection covers odd starts in the same period. Thus there are at most $30030$ templates. The lower bound is Proposition~\ref{prop:triangular-branch-template-lower}.
\end{proof}

\begin{corollary}[Triangular cacti with two degree-six vertices and connector attachment]\label{cor:double-branch-cactus-connector}
Let $H$ be a connected cactus all of whose blocks are triangles, with maximum degree at most six and exactly two degree-six vertices. Suppose the plain terminal path is attached at an original connector vertex of its triangular tree representation, strictly between the two degree-six vertices. Then the resulting graph $G$ is uniformly prime if and only if $\alpha(G)\ge\lceil |V(G)|/2\rceil$.
\end{corollary}
\begin{proof}
Necessity is general. Independence admissibility forces odd tail length; the structural representation follows as in Corollary~\ref{cor:double-branch-cactus-root}. Theorem~\ref{thm:double-branch-connector-complete} applies at the indicated original vertex.
\end{proof}

The double-fork classification now includes every vertex on the connector, both branch endpoints and all previously settled exterior roots. The remaining exterior-interior cases require different initial geometry, treated in the following subsection.

\subsection{Every exterior interior root and the full four-leaf classification}

Let $z,z'$ be the two degree-three vertices, joined by a connector of length $c\ge1$. At $z$ one exterior arm contains the specified root $w$. Denote the distance from $w$ to $z$ by $D$, the remaining outward distance to the leaf by $Q$, the length of the other exterior arm at $z$ by $A$, and the two exterior lengths at $z'$ by $r,s$. For an exterior interior root $D,Q\ge1$. The attachment to the plain path is at $w$, not at either branching vertex.

We distinguish four initial configurations, in each of which a stem leads to the first branch $z$.
\begin{enumerate}
\item[\(O\).] A complete interval has already been labeled through the odd maximum $a-1$, with specified distinct terminals $a-3,a-1$ and even boundary $a\equiv1\pmod3$. The stem of two triangles starts at the lower terminal; the variable outward arm starts at the upper terminal.
\item[\(J\).] At a new root $w$, with a plain path of length $t_0=1$ or $3$, the stem consists of one triangle, and the variable outward arm starts at $w$.
\item[\(K\).] A complete interval has been labeled through an odd maximum $a-1$, with even boundary $a\equiv0\pmod3$. The stem consists of one triangle at this maximum. The outward arm is already complete, so no new outward arm is needed.
\item[\(Z_q\).] At a new root with plain path of length $t_0=1$ or $3$, a stem of two triangles leads to $z$ and a fixed outward arm of length $q\in\{1,2\}$ leaves the root. There is no variable outward arm.
\end{enumerate}
The two old terminals in $O$, or the old maximum in $K$, are the only vertices shared with the preceding labeled graph. In $J,Z_q$ the new interval starts at the even label $a$. The prefix configurations leave the connector unfinished before the second branch; the direct cores include the connector and both branches.

\begin{lemma}[Exterior-root prefixes with a reserved second branch]\label{lem:exterior-double-prefixes}
In configurations $O,J$ consider a three-arm prefix, with one arm (the outward arm) leaving the upper old terminal or new root, and the remaining two from $z$. Of these remaining two one is the side and one the connector. The prefix lengths are listed in the order specified in each part. The outward index may be any index other than that of the connector. Put $b$ for the next unused label. The following seed groups exist.
\begin{enumerate}
\item If the connector is last and the other lengths are $1\le L\le M\le4$, there is a prefix $(L,M,u)$, $1\le u\le4$, whose connector terminal is $b-1$.
\item If the connector is second or third and $1\le L\le4$, there is a prefix $(L,x,y)$, $1\le y\le\min(x,2)$, $x\le4$, with the last two terminals $b-3,b-1$ and $b\equiv1\pmod3$.
\item If the connector is second or third and $R\in\{5,6,7\}$, there is a prefix $(R,x,y)$, $1\le y\le x\le R-1$, $y\le R-3$, in the three-track entry state of Lemma~\ref{lem:residue-three-track}, at $b\equiv1\pmod3$. If the outward index is first or third require $x\le R-2$ (in particular when the connector is second). In configuration $J$ with $t_0=3$, $a\equiv0\pmod3$, outward index first or third, replace $R=5$ by a two-port prefix $(5,x,y)$ with $1\le y\le\min(x,2)$, $x\le3$, when the target first length is five; otherwise use $R=8$ with the same three-port inequalities.
\item If the connector is first, for $p_0=4,5,6$ use a prefix $(p_0,x,y)$ with $1\le y\le x\le p_0$, and for $p_0=0,1,2,3$ use $(p_0,x,y)$ with $1\le y\le x\le6$. Its terminals are the canonical state $b+q(b),b-3,b-1$ of Lemma~\ref{lem:residue-three-track}, at $b\equiv1\pmod3$.
\item If the connector is second, for $1\le L\le4$ and $p=4,5$ use $(L,p,y)$ with $1\le y\le p+1$, last two terminals $b-3,b-1$, and $b\equiv1\pmod3$.
\end{enumerate}
In configurations $K,Z_q$ there are only two prefix arms at $z$. For a completed side of length $1\le A\le4$, there is a prefix $(A,u)$ with $1\le u\le4$ and connector last at $b-1$. There is a side-first prefix $(x,y)$ with $1\le y\le\min(x,2)$, $x\le4$, and a connector-first prefix $(p_0,x)$ for $p_0=4,5,6$, $1\le x\le p_0$. Both latter forms have terminals $b-3,b-1$, $b\equiv1\pmod3$.

All these seeds have original vertices odd, edge differences supported on the primes at most thirteen, and minimum plain leaf for $t_0=3$.
\end{lemma}
\begin{proof}
The certificate \texttt{exterior\_double\_templates.jsonl.gz} records these finite groups. The odd list starts with the two old terminals in $O$, the old maximum in $K$, or the root in $J,Z_q$. It then follows the stem, the fixed outward arm in $Z_q$, and the listed variable arms. The even offsets are the third vertices of the corresponding triangles. In $J,Z_q$ append the plain-path odd and even offsets in their respective orders from the root. A zero connector prefix in part 4 ends at $z$ itself, distinct from the other two terminals. One-port constraints require the last terminal to be at the maximum; two-port constraints require the final two positions and boundary congruence; three-port constraints require the entry relation, and part 4 requires its specific canonical offset. The number of new labels is twice the number of new triangular edges, plus $t_0+1$ in new-root configurations. The independent verifier \texttt{verify\_exterior\_double.py} reconstructs these shapes, checks the offsets, actual boundary, allowed lengths, prime support and complete union of edge gcd masks modulo $30030$. All required start classes are covered (the class one modulo three in $O$, zero in $K$, all even starts or the indicated congruence in $J,Z_q$). This proves the finite assertions for all integer starts in those classes. The two replacement groups in part 3 supply precisely the omitted cases.
\end{proof}

\begin{lemma}[Arbitrary-arm completion at the short exterior-root cores]\label{lem:exterior-double-short}
For each of the four initial configurations, when the connector length satisfies $1\le c\le5$, the complete extension exists for all positive variable exterior lengths, with the same support and plain-path conditions as in Lemma~\ref{lem:exterior-double-prefixes}, with the minimum plain leaf when $t_0=3$. The previous labeled interval is unchanged in $O,K$.
\end{lemma}
\begin{proof}
For $O,J$ order the four desired lengths as $R\le S\le U\le V$; distinguish the outward arm and the side arm at $z$, so the other two start at $z'$. In each group of equal fixed lengths, order the outward arm first, then the side arm, then the two remote arms. For $K,Z_q$ order the three desired lengths, distinguishing only the side at $z$. The finite direct core consists of the initial configuration, the connector of length $c$, then the four or three ordered arms. In the four-variable case use the following seed regimes, with $b$ the next unused label:
\begin{enumerate}
\item[0.] If $V\le4$, exact lengths $(R,S,U,V)$.
\item[1.] If $U\le4<V$, lengths $(R,S,U,V_0)$ with $1\le V_0\le5$, last terminal $b-1$.
\item[2.] If $S\le4<U$, lengths $(R,S,U_0,V_0)$, $1\le V_0\le\min(U_0,2)$, $U_0\le4$, last two terminals $b-3,b-1$ at $b\equiv1\pmod3$.
\item[3.] If $R\le6$ and $S\ge5$, let $S_0\in\{5,6,7\}$ be congruent to $S$ modulo three. Use $(R,S_0,U_0,V_0)$ with $1\le V_0\le U_0\le S_0-1$, $V_0\le S_0-3$, last three terminals in the three-track state and $b\equiv1\pmod3$.
\item[4.] If $R\ge7$ and $c=1$, take $R_0\in\{7,8,9\}$ congruent to $R$ and $S_0\in\{4,5,6\}$ congruent to $S-R+R_0$ modulo three. Use $(R_0,S_1,U_0,V_0)$ with $S_1\in\{S_0,S_0+3\}$, $1\le V_0\le U_0\le S_1-1$, $V_0\le S_1-3$, and all four terminals in the four-track state at $b\equiv1\pmod3$.
\end{enumerate}
For $R\ge7,c\ge2$, there is no need for a four-port direct core: use part 4 of Lemma~\ref{lem:exterior-double-prefixes} with $p_0=c-2$, ordering the two nonconnector sides by increasing target length. The two increments are positive and ordered, so Theorem~\ref{thm:ordered-three-four-opening} supplies the last two connector triangles and the four increments.

For the three-variable case, use exact lengths when all are at most four; when the first two are at most four and the last at least five, keep the first two fixed and choose the last seed length at most five, at the maximum. When the first desired length $R\le4$ and second $S\ge5$, use $(R,S_0,U_0)$ with $1\le U_0\le\min(S_0,2)$ and $S_0\le4$, last two ports as above. When $R\ge5$ choose $R_0\in\{5,6,7\}$ congruent to $R$ and use $(R_0,S_0,U_0)$ with $1\le U_0\le S_0\le R_0-1$, $U_0\le R_0-3$, and the three-track entry state.

The following replacements reduce certain short cores to a previously certified opening. In $K,Z_q$ with $c\ge2$ and $R\ge5$, put $p=c-2$. A connector-first prefix $(p,x)$, $1\le x\le4$, has terminals $b-3,b-1$, $b\equiv1\pmod3$, except for $K,c=4$. As the first-branch side has length at least five, the continuation there is positive, and the two-to-three opening of Theorem~\ref{thm:arbitrary-two-three-transition} completes the last two connector triangles, remote arms and remaining side. For $K,c=4$ use $(2,x)$ with $1\le x\le5$ if $A\ge6$, and the exact side-first prefix $(5,2)$ with connector terminal at the maximum if $A=5$. The latter permits the stem-two fork extension.

In $O,c=3$, the type-0 lengths $(1,4,4,4)$ with outward index one and side index two use the prefix $(1,1,x)$, $1\le x\le3$, with outward arm complete, connector second and side third. In $O,c=5$, the type-0 lengths $(3,3,4,4)$ with the same marked indices use $(3,3,3)$ with connector last at the odd maximum. These are completed by the two-to-three opening and the stem-two fork respectively. In type 3, for $O,c=3,4$ with $R=1,S_0=5$ and outward index one, or for $J,c=5,t_0=1,a\equiv2\pmod3$ with $R=1,S_0=5$, outward index one and side index four, use the prefix $(1,c-2,x)$ with $1\le x\le4$, outward complete and connector and side terminals $b-3,b-1$. The side is at least five and hence the two-to-three opening completes it and the second branch.

In five groups of type 4 for $O,c=1$ we relax the seed length conditions. With one-based outward and side indices $(i,j)$, the omitted groups $(i,j,R_0,S_0)$ are
\[
 (4,2,8,4),\quad (4,1,8,5),\quad (4,1,9,5),\quad
 (4,1,9,6),\quad (4,2,9,6).
\]
Replace them by seeds $(R_1,S_1,U_0,V_0)$ where $1\le R_1\le R_0$, $R_1\equiv R_0\pmod3$, $S_1\equiv S_0\pmod3$, and
\[
 1\le S_1\le R_1+((S_0-R_1)\bmod3),\qquad
 1\le V_0\le U_0\le S_1,\quad V_0\le S_1-3.
\]
Here the nonnegative residue in parentheses is taken in $\{0,1,2\}$. The seed still has the four-track entry state. The upper bound for $S_1$ is the least integer at least $R_1$ congruent to $S_0$. Since $S-R+R_1\ge R_1$ has that residue, $S_1\le S-R+R_1$. The new increments $(R-R_1,S-S_1,U-U_0,V-V_0)$ are therefore ordered nonnegative, with the first two divisible by three, the third exceeding the second by at least zero and the fourth by at least three. Grow all four equally by the first increment, retire the first, grow the last three equally by the difference of the first two increments, and retire the second. The remaining two increments are ordered and the last at least three, so the two-track exit applies even if the third increment equals the second. This proves the relaxed retirement condition used by these five groups.

The finite certificate records all these group families. In the odd list follow the old terminal(s) or new root, stem, fixed outward arm if present, connector and listed arms. The even list follows the corresponding triangles, with the plain-path convention of the preceding lemma. The verifier checks the exact offset permutations, edge differences and gcd masks, boundary and entry states. In the first three four-variable regimes it suffices to test the marked indices up to permutation of equal fixed target lengths; the three-variable case has the same symmetry for its one marked arm. In later regimes all placements are covered. The verifier derives the required groups from these length regimes and checks their full residue classes.

For the ordinary four-variable groups the completion is exactly the retirement argument of Theorem~\ref{thm:arbitrary-two-four-opening}: in parts 0--2 use the exact core, consecutive continuation or the two-track exit respectively. In part 3 grow the last three equally by $S-S_0$ before retiring the second, leaving $1\le U-S+S_0-U_0\le V-S+S_0-V_0$ and the last increment at least three. In part 4 the first two increments $R-R_0,S-S_1$ are ordered nonnegative multiples of three, the last two ordered and exceeding the second by at least one and three respectively. Theorem~\ref{thm:four-track-retirement} completes them. In the three-variable groups use the corresponding consecutive or two-track exit; for $R\ge5$ first grow the three tracks by $R-R_0$, then retire the first. The remaining lengths are positive, ordered and the last at least three. Thus the finite length bounds only concern seeds; all desired lengths are arbitrary.
\end{proof}

\begin{theorem}[Exterior-root double-branch completion]\label{thm:exterior-double-graft}
In each of $O,J,K,Z_q$ there is a labeling for arbitrary positive connector length $c$ and arbitrary positive variable exterior-arm lengths. For $J,Z_q$ the full plain terminal path may have any odd positive length; in the old-interval cases precisely the next two labels per new triangle are used, retaining all earlier labels. All differences introduced are supported on the primes at most thirteen.
\end{theorem}
\begin{proof}
For $1\le c\le5$ apply Lemma~\ref{lem:exterior-double-short}. For $c\ge6$ put $p=c-2\ge4$, reserving the last two connector triangles. In $O,J$, let $L\le M$ be the ordered lengths of the outward and side arms, maintaining their distinct origins. If $p\ge M$, put the connector last and use part 1 of Lemma~\ref{lem:exterior-double-prefixes} when $M\le4$. Extend its last arm consecutively to $p$. For $L\le4<M$ use part 2, and for $L\ge5$ use part 3 with the representative $R$ of $L$ modulo three; in the latter case grow all three tracks by $h=L-R$ and retire the first (or use the indicated two-port replacement with $h=0$). The final two increments $M-x-h,p-y-h$ are positive and ordered, with the second at least three. By the two-track exit the connector reaches $p$ at the maximum. Apply the stem-two fork extension of Theorem~\ref{thm:triangular-rooted-fork-extension} to add the last connector triangles and both remote arms.

If $p<L$, put the connector first, use part 4 with $p_0\in\{4,5,6\}$ congruent to $p$, and grow three tracks equally by $p-p_0$. The remaining side lengths are positive and ordered because $y\le x\le p_0$. The connector is the first canonical terminal, so Theorem~\ref{thm:ordered-three-four-opening} adds the required branches and completes both side increments.

In the remaining regime $L\le p<M$, put the connector second. If $L\le4$ and $p=4,5$, part 5 yields an exact connector prefix and side prefix $B_0\le p+1\le M$. Otherwise use part 2 when $L\le4$ and $p\ge6$; for $L\ge5$ use part 3 with $R$ congruent to $L$, including its specified replacement when necessary. Grow all three tracks by $h=L-R$ in the three-port case and retire the completed first arm; in the two-port case take $h=0$. The remaining connector distance $X=p-x-h\ge2$, because in part 3 $x\le R-2$, and the ordinary small case has $p\ge6,x\le4$ (the replacement with $L=5$ has $x\le3$). For $X\ge3$ the preserving two-track blocks $(3,3),(4,2),(5,4)$ and their compositions advance the connector exactly $X$ and the other arm by at most $X$. For $X=2$ use $(2,4)$. In this case $x-y\ge1$: for the ordinary two-port seed $p=6,x=4,y\le2$, for the exceptional seed $p=5,x=3,y\le2$, and for the three-port seed $p=L,x=R-2,y\le R-3$. Hence the other arm reaches $B_0\le p+1\le M$. With the connector at the lower port, if $B_0<M$ apply the two-to-three opening of Theorem~\ref{thm:arbitrary-two-three-transition}. If $B_0=M$, attach the triangle with labels $b-3,b,b+1$ at the lower port, valid at $b\equiv1\pmod3$. The new odd maximum and boundary $b+2\equiv0\pmod3$ permit the stem-one fork extension. This completes every case in $O,J$.

In $K,Z_q$ there is only one variable side of length $A$ at the first branch. If $p\ge A$, use the side-first two-arm prefixes of the preceding lemma. For $A\le4$ extend the connector from the maximum; for $A\ge5$ the two-port prefix $(x,y)$ leaves positive ordered increments $A-x,p-y$ with last at least three. In either case finish the connector at its maximum and apply the stem-two fork extension. If $p<A$, use the connector-first prefix $(p_0,x)$ with $p_0\in\{4,5,6\}$ congruent to $p$, then equal two-track blocks to reach $p$. The side prefix is at most $p<A$, so the two-to-three opening completes all remaining lengths. This proves the long-connector cases without reference to the size of either branch arm.

For the plain path in new-root configurations use a unit tail when the full length is one; for larger odd lengths use a three-edge tail at the interval shifted by $t-3$ and prepend the earlier consecutive labels at its minimum leaf. All operations use disjoint consecutive new labels and preserve the previously labeled part. Their supported differences give the claimed period.
\end{proof}

\begin{theorem}[All exterior interior roots of a double fork]\label{thm:double-branch-exterior-complete}
Let $T$ have exactly two degree-three vertices and no vertex of higher degree, and let $w$ lie strictly inside any exterior arm of $T$. Then for every positive $t$,
\[
 H(T,w;t)\text{ is uniformly prime}\quad\Longleftrightarrow\quad t\text{ is odd}.
\]
In positive cases $4\le\tau(H(T,w;t))\le30030$.
\end{theorem}
\begin{proof}
Necessity follows from the triangular-block independence bound. For odd $t$ use signed reflection to reduce to an even start. Write $D,Q$ for the two distances from $w$ as above. If $D=1$, configuration $J$ of Theorem~\ref{thm:exterior-double-graft} applies. If $D\ge Q+2$, use Theorem~\ref{thm:four-leaf-triangular-roots}. Thus $D\ge2,Q\ge D-1$. Take $t_0=1$ or $3$ as in the proof of Theorem~\ref{thm:complete-single-branch-expansion} and put $p=D-2$. For $p\ge5$ take the single-branch prefix at $p_0\in\{5,6,7\}$ congruent to $p$, then equal two-track blocks to reach $p$; the outward prefix length $q_0=s_0+p-p_0\le p-2<Q$. When $p\le4$ use the table row directly whenever $q_0=s_0\le Q$. If $q_0<Q$, the two ports $b-3,b-1$ with boundary $b\equiv1\pmod3$ lead to configuration $O$, with two stem triangles and outward increment $Q-q_0$. If $q_0=Q$, attach a triangle with labels $b-3,b,b+1$ at the lower port. The new odd maximum has boundary $b+2\equiv0\pmod3$; configuration $K$ completes the remaining stem triangle, connector and first- and second-branch arms.

It remains to treat $q_0>Q$. As in Theorem~\ref{thm:complete-single-branch-expansion}, inspecting the finite table with $Q\ge D-1$ leaves only $(D,Q)=(2,1),(2,2)$ and the nine pairs of part 2 of Lemma~\ref{lem:single-branch-prefixes}. For the latter take the one-port prefix with outward arm completed and two stem triangles reserved, then Corollary~\ref{cor:four-leaf-local-graft}. For $(2,1),(2,2)$ use configuration $Z_Q$ on the chosen $t_0$-tail. The minimum plain leaf in every case permits prepending the remaining $t-3$ labels when $t\ge3$. The support period $30030$ and signed reflection give the upper bound, and Proposition~\ref{prop:triangular-branch-template-lower} gives the lower bound.
\end{proof}

\begin{theorem}[Complete four-leaf triangular expansion classification]\label{thm:four-leaf-triangular-all-roots}
Let $T$ be any tree with at most four leaves, $w$ any original vertex of $T$ and $t\ge1$. If $T$ has at least one edge, then
\[
 H(T,w;t)\text{ is uniformly prime}\quad\Longleftrightarrow\quad t\text{ is odd}.
\]
Equivalently, within this class the independence condition
\[
\alpha(H(T,w;t))\ge\left\lceil |V(H(T,w;t))|/2\right\rceil
\]
characterizes uniform primality. For a trivial tree the graph is a path and is always uniformly prime. In all positive cases $\tau\le30030$; if $T$ has a branching vertex, $\tau\ge4$.
\end{theorem}
\begin{proof}
The nontrivial tree with at most three leaves is covered by Theorem~\ref{thm:complete-single-branch-expansion}. For four leaves the tree degree identity gives either a single degree-four vertex or two degree-three vertices. The first topology is covered by Theorem~\ref{thm:four-spider-triangular-all-roots}. In the second topology, Theorem~\ref{thm:four-leaf-triangular-roots} covers leaf roots, Theorem~\ref{thm:double-branch-root-complete} branch roots, Theorem~\ref{thm:double-branch-connector-complete} interior connector roots, and Theorem~\ref{thm:double-branch-exterior-complete} all exterior interior roots. These classes exhaust the original vertices. For a nontrivial core with an odd tail the independent set consisting of the triangle third vertices and alternating vertices on the tail has size $|V(H)|/2$; for an even tail the triangular-block independence bound excludes admissibility. Thus the equivalence with independence follows. For the trivial tree use consecutive labels along its path.
\end{proof}

\begin{corollary}[Full independence criterion for triangular cacti with at most four base-tree leaves]\label{cor:triangular-cactus-four-leaf-complete}
Let $H$ be a one-vertex graph or a connected cactus all of whose blocks are triangles. Suppose its degrees greater than four consist of either at most two degree-six vertices or one degree-eight vertex. Attach a positive-length plain terminal path at any vertex of $H$, forming $G$. Then
\[
 G\text{ is uniformly prime}\quad\Longleftrightarrow\quad\alpha(G)\ge\left\lceil |V(G)|/2\right\rceil.
\]
The number of triangular blocks, all their intervening chain lengths and the plain-path attachment are unrestricted.
\end{corollary}
\begin{proof}
Use the admissible-core reduction in the proof of Corollary~\ref{cor:triangular-cactus-degree-five}: a trivial core gives a path, and otherwise an admissible graph is the triangular expansion of a rooted tree with its original odd terminal length. The stated degree restrictions and the tree degree identity give at most four leaves. Apply Theorem~\ref{thm:four-leaf-triangular-all-roots}. The independence inequality is necessary in every uniformly prime graph.
\end{proof}

The four-leaf problem is thus fully resolved by the two- and three-to-four openings and the exterior- and connector-root completions. The next base-tree leaf count, five, includes three degree-three branches, a degree-four and a degree-three branch, or a single degree-five branch. The new local extensions do not by themselves assert arbitrary five-leaf configurations. The next subsection treats the one-branch topology with five leaves.

\section{Five-leaf triangular expansions: one degree-five branch}\label{nav:sec:five-spider-expansions}

The preceding four-leaf classification uses two nested recurrent states: after completing the first active arm, a four-terminal state leaves an admissible three-terminal state. We now add a fifth active terminal while retaining this nesting property. The new equal-growth block uses fifteen triangles, or thirty new labels, independent of the preceding labeled graph.

\begin{lemma}[A recurrent five-track state]\label{lem:residue-five-track}
For every $j\equiv4\pmod6$ modulo $210$ there is a nonempty finite set $M_j$ of ordered triples of negative odd offsets $(x,y,z)$ satisfying
\[
 -59\le x\le-5,\quad x\text{ odd},\qquad (y,z)\in S_j,
\]
where $S_j$ is the four-track entry relation of Lemma~\ref{lem:residue-four-track}, and $x,y,z,-3,-1$ are distinct. Let $b$ be even with $b\equiv1\pmod3$, and suppose the five specified current terminals of a coprimely labeled interval have labels
\[
 b+x,\quad b+y,\quad b+z,\quad b-3,\quad b-1,
 \qquad (x,y,z)\in M_{b\bmod210}.
\]
One can append exactly three triangles to each of the five tracks on the next thirty unused labels, with new terminal labels
\[
 b+30+X,\quad b+30+Y,\quad b+30+Z,\quad b+27,\quad b+29,
 \qquad (X,Y,Z)\in M_{(b+30)\bmod210}.
\]
Every new original vertex is odd-labeled, and all new edge differences have prime support among $2,3,5,7$. Iteration therefore permits any common nonnegative multiple of three on the five tracks. Removing the first terminal from the active list leaves an admissible four-track state.
\end{lemma}
\begin{proof}
The file \texttt{five\_track\_frontier.json} contains $8537$ transitions, one for each input triple in the sets $M_j$. There are between $116$ and $380$ input triples in each of the $35$ boundary classes. The odd list consists of the five old offsets followed by the three successive new original vertices of each track in order; the even list contains the fifteen triangle third vertices in that order. The checker \texttt{verify\_five\_track.py} independently verifies that the old offsets are correct and distinct, the new odd and even offsets form the required permutations of $[0,29]$, and the last vertices of the five tracks have precisely the stated output offsets. It checks all $45$ edges of each row for both smooth prime support and $\gcd(j+i,|i-h|)=1$ on an edge of offsets $(i,h)$. These checks establish the coprimality on the whole residue class, since $210$ contains all the primes in the edge differences. Finally the checker tests $(y,z)\in S_j$ at every input and membership of every output in the next input set. In particular no search failure or unverified continuation is used. The step of thirty labels preserves $b\equiv1\pmod3$; the verified output relation permits repetition, and the nesting property permits retirement. Every block meets the previous labeling only at the specified old terminals.
\end{proof}

\begin{theorem}[Successive retirement of five active arms]\label{thm:five-track-retirement}
From any state in Lemma~\ref{lem:residue-five-track}, prescribe additional lengths
\[
 0\le L_1\le L_2\le L_3\le L_4\le L_5,
 \qquad L_1\equiv L_2\equiv L_3\equiv0\pmod3.
\]
If $L_4=L_3$, or $L_4-L_3\ge3$, or $L_5-L_3\ge3$, the labeling extends on the next $2\sum_{i=1}^5 L_i$ labels, with the fifth terminal at the new odd maximum. All new edge differences have prime support among $2,3,5,7,11,13$.
\end{theorem}
\begin{proof}
Grow the five tracks equally by $L_1$ using $L_1/3$ blocks, and remove the first from the active list. The suffix is an input of Lemma~\ref{lem:residue-four-track}. Apply Theorem~\ref{thm:four-track-retirement} to the four additional lengths $L_2-L_1,\ldots,L_5-L_1$. Its ordering, congruences and exit condition follow immediately from the hypotheses here. The resulting total increments on the designated arms are precisely $L_i$. The conclusion also holds when some increments vanish, since retirement then requires no new block. The earlier labels and edges are unchanged.
\end{proof}

We use the following initial configurations for a spider with one branch of degree five. All arm and stem lengths count original edges, each expanded into a triangle. A variable arm is a path starting at the specified attachment vertex. The number $k$ of variable arms is four or five, as indicated below.
\begin{enumerate}
\item[\(C\).] A new center with five variable arms, $k=5$, and a plain path at the center.
\item[\(G\).] A previously labeled interval ending at an odd maximum $a-1$. Two stem triangles from that maximum reach a new branch, from which four variable arms start, $k=4$. There is no new plain path.
\item[\(L\).] A new root with one stem triangle leading to a branch with four variable arms, $k=4$, and a plain path at the root.
\item[\(O\).] A previous labeled interval through the odd maximum $a-1$, with distinct specified terminals $a-3,a-1$, $a$ even and $a\equiv1\pmod3$. A stem of two triangles from the lower terminal reaches a branch with four variable arms; a fifth variable arm starts at the upper terminal, $k=5$.
\item[\(J\).] A new root with a stem of one triangle to a branch with four variable arms. A fifth variable arm and the plain path start at the root, $k=5$.
\item[\(K\).] An odd maximum $a-1$ of a complete previous interval, with $a\equiv0\pmod3$. One stem triangle from that maximum reaches a branch with four variable arms, $k=4$.
\item[\(Z_q\).] A new root with a stem of two triangles to the branch with four variable arms and a fixed outward triangular arm of length $q\in\{1,2\}$ at the root, $k=4$. The plain path also starts at the root.
\end{enumerate}
In all cases the next unused label $a$ at the start of this configuration is even. For the new-root configurations, initially take a plain path of length $t_0=1$ or $3$. In $O,J$ mark one of the $k$ variable-arm indices as the outward arm; the remaining arms emanate from the branch. All variable lengths are positive.

\begin{lemma}[Finite seeds with up to five active terminals]\label{lem:five-track-seeds}
In each of the preceding configurations, let the sorted desired variable lengths be $A_1\le\cdots\le A_k$. Write $b$ for the next unused label after a seed. Use the following groups.
\begin{enumerate}
\item[0.] If $A_k\le4$, use the exact lengths, without terminal constraints.
\item[1.] If $A_{k-1}\le4<A_k$, complete the first $k-1$ arms and use a last length at most five, with last terminal $b-1$.
\item[2.] If $A_{k-2}\le4<A_{k-1}$, complete the first $k-2$ arms and use last two lengths $(u,v)$ with $1\le v\le\min(u,2)$, $u\le4$. Their terminals are $b-3,b-1$, $b\equiv1\pmod3$.
\item[3.] If $A_{k-3}\le6$ and $A_{k-2}\ge5$, after excluding the preceding cases, complete the first $k-3$ arms. Let $B_0\in\{5,6,7\}$ be congruent to $A_{k-2}$ modulo three. Use last three lengths $(B,u,v)$ with $4\le B\le B_0$, $B\equiv B_0\pmod3$, and
\[
 1\le v\le u\le B,\qquad v\le B-3.
\]
Their three terminals have the entry state of Lemma~\ref{lem:residue-three-track}, $b\equiv1\pmod3$.
\item[4.] For $k=4$ and $A_1\ge7$, or for $k=5$ and $A_1\le6$, $A_2\ge7$, let $R=A_{k-3}$ and $S=A_{k-2}$. Complete the first $k-4$ arms (none when $k=4$). Let $R_0\in\{7,8,9\}$ and $S_0\in\{4,5,6\}$ be congruent to $R$ and $S$, respectively. Use last four lengths $(r,s,u,v)$ with
\[
 1\le r\le R_0,\quad r\equiv R_0\pmod3,\qquad
 1\le s\le r+((S_0-r)\bmod3),\quad s\equiv S_0\pmod3,
\]
\[
 1\le v\le u\le s,\qquad v\le s-3.
\]
Their terminals are in the four-track state of Lemma~\ref{lem:residue-four-track}, $b\equiv1\pmod3$.
\item[5.] For $k=5$ and $A_1\ge7$, let $R_0\in\{7,8,9\}$ and $S_0,U_0\in\{4,5,6\}$ be congruent to $A_1,A_2,A_3$ respectively. Use lengths $(r,s,u,v,w)$ with
\[
 1\le r\le R_0,\quad r\equiv R_0\pmod3,\qquad
 1\le s\le r+((S_0-r)\bmod3),\quad s\equiv S_0\pmod3,
\]
\[
 1\le u\le s+((U_0-s)\bmod3),\quad u\equiv U_0\pmod3,
 \qquad 1\le w\le v\le u,\quad w\le u-3.
\]
All five terminals are in the five-track state of Lemma~\ref{lem:residue-five-track}, $b\equiv1\pmod3$.
\end{enumerate}
The residues in parentheses in parts 4 and 5 are the nonnegative residues modulo three. The seed length choices and templates may depend on $a\bmod30030$. In $O,J$ the outward index is arbitrary, with permutation of equal fixed target lengths allowed. All original vertices have odd labels, all differences are supported on primes at most thirteen, and for $t_0=3$ the plain leaf has the minimum label, with the following stated replacements.

For $J,t_0=3$, part 0 with all five desired lengths equal to two, replace the minimum-leaf seed by a free-leaf three-edge seed on every even start, and a five-edge minimum-leaf seed on every even start. Equal desired lengths make the outward index immaterial.

In part 5 for $O$ only, the ordinary five-port groups are needed on the complement of a set $D$ of $289$ residues modulo $30030$, all even and one modulo three, explicitly listed in \texttt{five\_track\_fallback.json}. The outward index need only be one of the first four. For the exceptional input residues use the following additional configuration $O'$: its old terminals are $a-9,a-1$, $a\equiv1\pmod3$ even; a stem of two triangles leaves the lower terminal and the outward arm leaves the upper terminal. The same part-4 groups with $k=5,A_1=4,5,6$ and outward index one, and part-5 groups with outward index among the first four, are available in $O'$ on the shifted start residues $D+6$ modulo $30030$.
\end{lemma}
\begin{proof}
The file \texttt{five\_track\_seeds.jsonl.gz} gives the finite certificate for these configurations and permitted length profiles. For parts 0--2 in $O,J$ any two equal fixed target lengths can be interchanged along with their arm indices, so it suffices to record the first index among equal lengths in the ordered target profile. For parts 3--5 all indices are tested. In $O$ the input class is $a\equiv1\pmod3$, in $K$ it is $a\equiv0\pmod3$, and in the other forms all even starts are required (split by the start modulo three for parts 2--5). The odd list begins with the old terminal(s) or new root, follows the stem if present, the fixed outward arm in $Z_q$, and the variable arms in the indicated order. The even offsets give the third vertices of the corresponding triangles. Append the plain-path odd and even offsets respectively in their order from the root. The signed tail length $-3$, when used, signifies three edges with unrestricted leaf position; the other tails of length greater than one have minimum leaf.

The independent checker \texttt{verify\_five\_track.py} derives the required groups and the allowed lengths from the preceding regimes, reconstructs the shapes and every edge, tests their offset permutations, old labels, output terminal positions, actual boundary congruence, state membership, and the prime support and gcd masks. For a seed with $h$ stem triangles, $q$ fixed outward triangles (zero except in $Z_q$), and variable lengths $\ell_i$, the boundary is
\[
 b=a+2(h+q+\textstyle\sum_i\ell_i)+\varepsilon,
 \qquad \varepsilon=0\text{ for old-interval forms, or }|t_0|+1\text{ otherwise}.
\]
The union of the valid masks in every group covers its entire required residue set modulo $30030$, including the replacement groups and the explicitly restricted sets for $O,O'$. The old offsets in $O'$ are tested separately; its new order is the same as in $O$. The new five-track relation and the earlier state relations have period $210$, a divisor of $30030$. Thus the exact check on the full period proves the statements for every integer start. All prescribed finite groups are considered; the output state constraints are verified separately from the arithmetic edge tests.
\end{proof}

\begin{theorem}[Unrestricted four- and five-arm completion in the seven initial forms]\label{thm:five-arm-local-completion}
Every configuration $C,G,L,O,J,K,Z_q$ admits the indicated labeling for arbitrary positive variable-arm lengths. The prior labeling is unchanged in $G,O,K$, and the new vertices use exactly the next consecutive labels. In new-root cases the full plain tail may be any odd positive length. The introduced edge differences have prime support among $2,3,5,7,11,13$.
\end{theorem}
\begin{proof}
Sort the desired lengths and keep the outward index if present. Use Lemma~\ref{lem:five-track-seeds}. In parts 0 and 1 the labeling is complete or the final arm simply continues consecutively. In part 2 its last two increments are nonnegative and ordered with the latter at least three, because $A_{k-1}\ge5$, $u\le4$, $v\le2$ and $u\ge v$. The two-track exit of Lemma~\ref{lem:two-track-short-exit} applies.

In part 3 the representative $B_0$ fits beneath the target $A_{k-2}\ge5$, so $B\le A_{k-2}$. Grow the last three tracks equally by $A_{k-2}-B$, a nonnegative multiple of three, then retire the now completed arm. The two remaining increments are
\[
 A_{k-1}-A_{k-2}+B-u,\quad A_k-A_{k-2}+B-v.
\]
They are nonnegative, ordered, and the latter at least three. These properties suffice even when the first increment is zero. Apply the two-track exit.

For part 4 put $R=A_{k-3}$, $S=A_{k-2}$. Since $R_0$ is the least integer at least seven congruent to $R$, the representative $r$ fits beneath $R$. The integer $S-R+r$ is at least $r$ and has residue $S_0$, hence $s\le S-R+r$. Thus the four increments
\[
 R-r,\quad S-s,\quad A_{k-1}-u,\quad A_k-v
\]
are ordered nonnegative, the first two divisible by three. The third is at least the second because $u\le s$, and the fourth exceeds the second by at least three since $v\le s-3$. The four-track retirement theorem applies.

For part 5 first suppose the ordinary seed is available, and, for $O$, that the outward index is not five. Put $R=A_1,S=A_2,U=A_3,V=A_4,W=A_5$. By the same residue argument $r\le R$, $s\le S-R+r$ and $u\le U-S+s$. It follows that
\[
 0\le R-r\le S-s\le U-u\le V-v\le W-w,
\]
where the first three increments are multiples of three, the fourth is at least the third and the fifth exceeds the third by at least three. All seed lengths therefore fit; Theorem~\ref{thm:five-track-retirement} completes them. If in $O$ or $O'$ the outward index is five, interchange the final two desired arms for the purpose of selecting a part-5 seed, so the outward index is four instead. The first three increments remain ordered nonnegative multiples of three. Grow the five tracks by the first increment, retire the first, grow the four remaining tracks by the difference of the first two increments, retire the second, then grow the three remaining tracks by the difference of the second and third increments and retire the third. The two residuals at the lower and upper ports are now
\[
 X=W-U+u-v,\qquad Y=V-U+u-w,
\]
respectively. Both are nonnegative and $Y\ge3$. If $X\le Y$ use the two-track exit. If $X>Y$, the exchange block of Lemma~\ref{lem:triangular-terminal-exchange} advances each by three and interchanges the two terminal positions. The remaining ordered lengths are $Y-3,X-3$. The two-track exit applies except when $Y=4,X=5$; in that case the preserving block $(5,4)$ itself completes both paths, without exchange. Thus no terminal-maximum condition is needed for the interchanged case.

Finally, in $O$ with all desired lengths at least seven and the input residue in $D$, first append three consecutive triangles on the outward track at the odd maximum $a-1$. The next unused label is $a+6$, the old stem terminal has offset $-9$ from it, and the outward terminal has offset $-1$. This is $O'$ at an input residue of $D+6$. The four branch-arm lengths are unchanged and at least seven; the outward length is reduced by three, hence is at least four. If the new minimum is at most six it is the outward arm, so the additional part-4 seed applies. Otherwise the additional part-5 seed applies, with the same exchange argument if the outward arm is largest. The old terminal positions and actual increments establish the desired extension of the original $O$. The cases of the lemma and these substitutions exhaust all desired profiles for $k=4$ and $k=5$.

For $C,L,J,Z_q$ use the unit-tail seed when the actual tail has length one. For an odd length $t\ge3$ take the three-tail seed at $a_*=a+t-3$, where $a$ is the full interval start, then prepend $t-3$ earlier consecutive labels at the minimum leaf. In the exceptional all-two-arm group in $J$, if $t=3$ instead use the free-leaf seed on the full interval without prepending. If $t\ge5$ use the five-edge minimum-leaf seed at $a+t-5$ and prepend only $t-5$ labels. Every step preserves the plain path and old edges, and uses exactly its new labels.
\end{proof}

\begin{theorem}[Complete classification for a five-leg triangular spider at every root]\label{thm:five-spider-triangular-all-roots}
Let $T$ be a tree with exactly one vertex of degree five and all other degrees at most two. For any original vertex $w$ and every positive integer $t$,
\[
 H(T,w;t)\text{ is uniformly prime}\quad\Longleftrightarrow\quad t\text{ is odd}.
\]
In the positive cases $4\le\tau(H(T,w;t))\le30030$, and there is no restriction on the five exterior-arm lengths or the attachment position.
\end{theorem}
\begin{proof}
The triangular-block independence bound excludes even tails. For odd $t$ take an even start by signed reflection. At the center use form $C$. At a leaf root at distance $D\ge2$ from the center, begin consecutively from the plain leaf to the root, whose label is then an odd maximum. Use $D-2$ consecutive triangles followed by form $G$ to reach the center and supply its other four arms. A leaf root at distance one is form $L$.

Let $w$ now lie strictly inside an exterior arm, at distance $D\ge1$ from the center and distance $Q\ge1$ from the leaf in the opposite direction. For $D=1$ use $J$. If $D\ge Q+2$, use the triangular chain $C(Q,D-2;t)$ of Theorem~\ref{thm:all-triangular-chain-tail}, labeling its longer arm in the center direction with terminal at the odd maximum. Form $G$ supplies the remaining two stem triangles and four arms. Hence only $D\ge2,Q\ge D-1$ remains.

Use $t_0=1$ for $t=1$, otherwise a provisional minimum-leaf three-edge tail at the shifted start $a+t-3$. Put $p=D-2$. For $p\ge5$, take $p_0\in\{5,6,7\}$ congruent to $p$ and the prefix table of Lemma~\ref{lem:single-branch-prefixes}; equal two-track blocks reach the stem length $p$, with outward prefix $q_0=s_0+p-p_0\le p-2<Q$. For $p\le4$ use the table directly when its second length $q_0=s_0\le Q$. If $q_0<Q$, apply form $O$ to the two remaining stem triangles and outward increment $Q-q_0$, in the state $b-3,b-1$, $b\equiv1\pmod3$. If $q_0=Q$, use the triangle with labels $b-3,b,b+1$ at the lower port. Its differences three, four and one are coprime since $b\equiv1\pmod3$. The resulting odd maximum and boundary $b+2\equiv0\pmod3$ permit form $K$ for the last stem triangle and four arms.

If $q_0>Q$, the exceptional pairs from the table are exactly the same eleven pairs as in Theorem~\ref{thm:complete-single-branch-expansion}. For the nine pairs of part 2 of Lemma~\ref{lem:single-branch-prefixes}, use its one-port prefix with the outward arm completed and two stem triangles reserved. Form $G$ finishes the graph. For $(D,Q)=(2,1),(2,2)$ use $Z_Q$ on the full odd tail, by Theorem~\ref{thm:five-arm-local-completion}, and no additional prepending is necessary. In all other prefix cases the minimum plain leaf permits prepending $t-3$ earlier consecutive labels if $t\ge3$. This exhausts the root positions. The support of every edge difference is contained among primes at most thirteen, and the template choices, including reflection, may be fixed by the start modulo $30030$. This gives the upper bound; Proposition~\ref{prop:triangular-branch-template-lower} gives the lower bound.
\end{proof}

\begin{corollary}[Triangular cacti with one degree-ten core vertex]\label{cor:triangular-cactus-degree-ten}
Let $H$ be the one-vertex graph or a connected cactus all of whose blocks are triangles. Suppose $\Delta(H)\le10$, with at most one vertex of degree greater than four. Attach a positive-length plain terminal path at any vertex of $H$, forming $G$. Then
\[
 G\text{ is uniformly prime}\quad\Longleftrightarrow\quad
 \alpha(G)\ge\left\lceil |V(G)|/2\right\rceil.
\]
The number of triangles and the position and length of the attached path are unrestricted.
\end{corollary}
\begin{proof}
Use the admissible-core reduction in the proof of Corollary~\ref{cor:triangular-cactus-degree-five}: a trivial core gives a path, and otherwise an admissible graph is the triangular expansion of a rooted tree with its original odd terminal length. The base tree is a path or has one branch of degree three, four or five. Apply Theorems~\ref{thm:four-leaf-triangular-all-roots} and~\ref{thm:five-spider-triangular-all-roots}. The independence inequality is necessary in every uniformly prime graph.
\end{proof}

The five-terminal state and its retirement are local to the specified terminal labels and do not depend on the shape of the preexisting graph. In particular they provide an entry relation for constructions with five simultaneously active triangular paths arising from several branching vertices. The remaining five-leaf tree topologies, with degree-four and degree-three vertices or with three degree-three vertices, require separate branching openings. The next subsection develops selectable interfaces for the mixed-degree topology.

\section{Five-leaf triangular expansions: degree-three and degree-four branches}\label{nav:sec:mixed-degree-expansions}

The nested five-track state is sufficient after the new branch has been introduced, but before the opening we must select the old terminal positions. A fixed choice of the first old offsets is unnecessarily restrictive for the small opening cores. We therefore first establish an exact routing property of the preceding three- and four-track relations. Each route retains the identity of every track and uses two equal-growth blocks, not an arbitrary rearrangement of its labels.

\begin{lemma}[Routing of three and four active tracks]\label{lem:three-four-routing}
For $j\equiv4\pmod6$ modulo $210$ there are sets $B^{(3)}_j\subseteq A_j$ and $B^{(4)}_j\subseteq S_j$, with
\[
 2\le |B^{(3)}_j|\le4,\qquad 7\le |B^{(4)}_j|\le24,
\]
where $A_j,S_j$ are the entry relations of Lemmas~\ref{lem:residue-three-track} and~\ref{lem:residue-four-track}. From any three-track entry at boundary $a$, three triangles may be appended to each track using the next eighteen labels, with final state any specified member of $B^{(3)}_{(a+18)\bmod210}$. Also six triangles may be appended to each track using the next thirty-six labels, with final state \emph{any specified member} of $B^{(3)}_{(a+36)\bmod210}$. From any four-track entry at boundary $a$, six triangles may be appended to each track using the next forty-eight labels, with final state any specified member of $B^{(4)}_{(a+48)\bmod210}$. Every new edge difference is supported on $2,3,5,7$.
\end{lemma}
\begin{proof}
For three tracks, the file \texttt{three\_direct\_routes.json} has $473$ one-block records and \texttt{three\_routes.json} has $476$ two-block records, consisting of a boundary residue, input, intermediate and output offsets and the two consecutive three-track blocks. For four tracks \texttt{four\_routes.json} has $13720$ corresponding records with pairs of older offsets. The target sets are the distinct recorded outputs at the final residue. In each block the new odd offsets are given in successive groups of three along the designated paths, and the even offsets give the third vertices of their triangles in the same order. In the four-track file the old offsets precede the new ones.

The independent checker \texttt{verify\_routed\_opening.py} reconstructs each block, verifies the offset permutations, old and final terminal positions, prime support and all edge gcd conditions modulo the period $210$. It checks membership of the input and intermediate states in the earlier relations. In particular it verifies the \emph{entire Cartesian product}: for every initial state of $A_j$ (respectively $S_j$), there is a record for every member of the target set at $j+18$ and $j+36$ (respectively $j+48$). The sizes of the target sets are as stated and no boundary residue is omitted. Thus the verified block or two blocks give the specified route, retaining the old labeling and the track order. Since each new edge is supported on primes dividing $210$, the gcd checks establish each route for every integer boundary in its residue class.
\end{proof}

Consider two opening shapes. In $P_3$, three old terminals have labels $a+x,a-3,a-1$, where $a$ is even, $a\equiv1\pmod3$ and $x\in B^{(3)}_{a\bmod210}$. A stem of two triangles from the first terminal ends in a branch with three new arms, and one continuing arm starts at each of the other two terminals. In $P_4$, four old terminals have labels $a+x,a+y,a-3,a-1$, with $(x,y)\in B^{(4)}_{a\bmod210}$. Two stem triangles from the first terminal end in a branch with two arms, and one continuing arm starts at each of the other three terminals. Each shape has five variable arms. Order their desired lengths as $A_1\le\cdots\le A_5$; mark the continuing arms, in the order of their old terminal positions. We require the continuing lengths to be nondecreasing in that order.

\begin{lemma}[Selectable five-port opening seeds]\label{lem:selectable-five-opening-seeds}
For each of $P_3,P_4$, every even $a\equiv1\pmod3$ and any ordered positive variable lengths with $A_1\le9$, there is a choice of input state in the indicated target set and a finite seed for that state using the length regimes 0--4 of Lemma~\ref{lem:five-track-seeds} with $k=5$ when $A_1\le6$. The continuing indices are marked. The prescribed output states are exactly those in that lemma. When $7\le A_1=R\le9$, complete this first arm, choose $S_0,U_0\in\{4,5,6\}$ congruent to $A_2,A_3$, and take lengths $(R,s,u,v,w)$ with $1\le s\le R+((S_0-R)\bmod3)$, $s\equiv S_0\pmod3$, $1\le u\le s+((U_0-s)\bmod3)$, $u\equiv U_0\pmod3$, and $1\le w\le v\le u$, $w\le u-3$. The last four terminals have the four-track entry state at $b\equiv1\pmod3$. In part 2, for the first three lengths $(4,4,4)$ and marked indices $\{4,5\}$ in $P_3$ or $\{1,4,5\}$ in $P_4$, one may take $u\le5$ rather than $u\le4$. All new labels form the required consecutive interval, all original vertices are odd-labeled, and the edge differences are supported on the primes at most thirteen.
\end{lemma}
\begin{proof}
The certificate \texttt{routed\_opening\_templates.jsonl.gz} contains the finite opening seeds. For each shape and each length group of the five ordinary regimes and the additional completed-first-arm groups, the odd offset list starts with the three or four old offsets, then follows the two stem vertices and the five arms in order. Each marked arm starts at its specified continuing terminal, and each unmarked arm starts at the stem end. The even list gives the third vertices of the corresponding triangles. For the first three regimes it suffices to place marked indices first within groups of equal fixed target lengths; in the later regimes all marked subsets of the appropriate size are included. The two stated replacements of part 2 keep $v\le2$, so $u\le5$ fits the fourth desired length, which is at least five.

The independent checker derives all required groups from the length regimes, reconstructs the shapes, tests the full new offset permutations and the actual old offsets, and verifies all edges and prime support. There are $2(2+\sum_i\ell_i)$ new labels for seed lengths $\ell_i$. The checker tests the required final terminal positions, boundary congruence and applicable entry relation at the actual next boundary. It also checks that the old offsets of each template are in the selectable input set at every start in its valid mask. The union of those masks over the allowed seeds and input states covers every even $a\equiv1\pmod3$ modulo $30030$ in each prescribed group. This is a statement about a choice of old state, not about every old state admitting every opening. Because the entire edge and state test is periodic in $a$ modulo $30030$, the mask coverage proves the lemma for arbitrary starts in the required congruence class.
\end{proof}

\begin{theorem}[Selectable and routed three- and four-to-five branching extensions]\label{thm:routed-five-opening}
For every positive set of five variable-arm lengths in $P_3$ or $P_4$ with at least one length at most nine, with the continuing lengths ordered along their ports, there is an input state in the indicated selectable set for which the extension exists on exactly the next two labels per new triangle. The previous labeling is unchanged, and all differences introduced are supported on primes at most thirteen.

More generally, start at \emph{any} three- or four-track entry of Lemma~\ref{lem:residue-three-track} or Lemma~\ref{lem:residue-four-track}. For any integer $h\ge1$ for three tracks, or $h\ge2$ for four tracks, the stem from the first terminal may have length $3h+2$, with respectively three or two new arms of arbitrary positive lengths at its end. Suppose each of the other continuing arms has length at least $3h+1$, in nondecreasing order along the corresponding ports, and at least one of the five lengths remaining after this common growth of $3h$ (including all new branch arms, which have not yet grown) is at most nine. Then this entire extension exists with the same support and preservation of the prior labeling.
\end{theorem}
\begin{proof}
For a selected input and seed, apply the ordered retirement argument of Theorem~\ref{thm:five-arm-local-completion}. In part 0 the entire extension is already labeled; in part 1 extend the last arm consecutively. In part 2 the two residuals are ordered nonnegative integers and the last is at least three. This also holds for the modified groups, where the first residual may be zero. Part 3 grows the last three tracks until their first is complete; the remaining two lengths are ordered nonnegative and the last at least three. In part 4 the residue inequalities make the first two increments ordered nonnegative multiples of three and yield the conditions of Theorem~\ref{thm:four-track-retirement}; for the additional completed-first-arm groups the bound $s\le R+((S_0-R)\bmod3)\le A_2$ follows from $A_2\ge R$ and its residue, and $u\le A_3-A_2+s$ by the same argument. Thus the four active increments are ordered, the first two divisible by three, and the last exceeds the second by at least three; the four-track retirement theorem again applies. The inequalities are independent of the old graph and of the marked arm origins, so the same proof applies to both opening shapes. In particular only the selected terminals are shared with the preceding labeling.

For the routed extension put $e=1$ for three tracks and $e=2$ for four tracks. First append $3(h-e)$ triangles on every active track by ordinary recurrent blocks. The boundary for the subsequent opening is determined by the lengths, not by the particular labels at the terminals. The residual continuing lengths after $3h$ triangles have been appended are positive and still ordered, and the minimum of the five residual or new lengths is at most nine by hypothesis. Choose the required input state by the first assertion at the eventual boundary for these residual lengths and the prescribed new branch arms. Lemma~\ref{lem:three-four-routing} routes the current terminals to this state in $e$ more equal blocks. The first track has advanced exactly $3h$ triangles toward the new branch; apply the selected two-stem opening to supply the remaining two stem triangles, the new branch arms and the residual continuing lengths. This gives every specified increment with the required labels. No assumption that the original state itself admits a two-stem opening is needed.
\end{proof}

We next apply the routing theorem to attachment at either branch of a tree having exactly one degree-three vertex and one degree-four vertex. Let $k=3$ or $4$ be the degree of the root branch. The other branch has degree $7-k$. Write the root exterior lengths as $A_1\le\cdots\le A_{k-1}$, and the connector length as $c$. Put $p=c-2$ when $c\ge2$, reserving two triangles for the second branch. We order the $k$ targets consisting of the exterior lengths and the connector prefix length $p$, with all exterior lengths equal to $p$ placed before the connector. Let $j$ be the number of exterior lengths at most $p$, so that the connector is in position $j+1$. When $j=k-1$ the root exterior arms can all be completed first. Otherwise there are still $k-j-1$ longer exterior arms.

\begin{lemma}[Ordered prefixes for a reserved mixed-degree connector]\label{lem:mixed-degree-prefixes}
Take $k=3,4$, $0\le j\le k-2$, and $0\le m\le j$. Let the first $m$ exterior targets be fixed lengths $1\le A_1\le\cdots\le A_m\le6$. The next $l=j-m$ exterior targets, if any, are at least seven. Choose representatives $R_1\in\{7,8,9\}$ for the residue modulo three of the first such target and $R_i\in\{4,5,6\}$ for the residues of the subsequent ones. Write $P_0\in\{4,5,6\}$ for the residue representative of the connector prefix target $p$. On an even-start interval with a new root and a plain tail of length $t_0=1$ or $3$, the following finite prefixes exist. All edge differences are supported on primes at most thirteen, and the three-edge tail has its minimum leaf.

The first $m$ seed arms have the exact fixed lengths. For the next $l$ arms choose lengths $r_1,\ldots,r_l$ with
\[
 4\le r_1\le R_1,\quad r_1\equiv R_1\pmod3,
\quad 4\le r_i\le r_{i-1}+((R_i-r_{i-1})\bmod3),\quad r_i\equiv R_i\pmod3.
\]
If $l=0$ take connector prefix $p_0=P_0$. Otherwise choose $p_0\equiv P_0\pmod3$ with
\[
 4\le p_0\le r_l+((P_0-r_l)\bmod3)-\delta,
\]
where $\delta=3$ if $k=4,j=1$, and $\delta=0$ otherwise. The remaining $k-j-1$ arms have seed lengths in nonincreasing order between one and $p_0$. The final $k-m$ terminals are in the corresponding two-, three- or four-track entry state, at next even boundary $b\equiv1\pmod3$.

There are also exact short-middle prefixes. For $k=3,j=1,p=3$ and $k=4,j=2,p=3$, complete the first $j$ sides (each at most three), take connector length exactly three and the last side prefix between one and three, with the two-port state. For $k=4,j=1,p=3,4,5,6$, complete the first side (at most $p$), take connector length exactly $p$ and two longer-side prefixes in nonincreasing order between one and $p$, with the three-port state specifically canonical.
\end{lemma}
\begin{proof}
The same finite certificate contains the prefix groups. There are $1224$ ordinary groups and $162$ exact short-middle groups, with the indicated values of $k,j,m$ and representatives, each split by tail length and start residue modulo three. All arms leave the new root. The seed lists follow the root, the arms in order (connector in position $j+1$) and the plain path as before. The checker derives the allowed length profiles from exactly the displayed inequalities, reconstructs every edge and tests the offset permutations, the minimum leaf, the output terminal relation and boundary congruence $b=a+2\sum_i\ell_i+t_0+1$. The union of valid masks of the permitted profiles covers every even start in the specified class modulo $30030$ in each group. The state relations have period $210$, which divides $30030$, so all starts are covered. All length choices in the prefix are bounded independently of the actual targets.
\end{proof}

\begin{theorem}[Mixed-degree branch roots in the certified connector regimes]\label{thm:mixed-degree-long-branch-roots}
Let $T$ be a tree having one vertex of degree three, one of degree four, and every other vertex of degree at most two. Attach the positive plain path at either branching vertex $w$. Let $c\ge3$ and $p=c-2$. Let $j$ be the number of exterior arms at $w$ of length at most $p$, and put $k=\deg_T(w)$. In the regimes below,
\[
 H(T,w;t)\text{ is uniformly prime}\quad\Longleftrightarrow\quad t\text{ is odd}.
\]
The following regimes with $j\ge1$ place no further restrictions on the exterior-arm lengths:
\[
\begin{array}{c|c|c}
 k&j&\text{condition on }p\\\hline
 3,4&k-1&p\ge1\\
 3&1&p\ge3\\
 4&2&p\ge3\\
 4&1&p\ge3.
\end{array}
\]
For $j=0$, the same conclusion holds if $p\ge7$ for $k=3$ or $p\ge10$ for $k=4$, provided either an exterior arm at the second branch has length at most nine, or $A_1\le p+10-P_0$, with $P_0\in\{4,5,6\}$ congruent to $p$ modulo three. In all positive cases $4\le\tau(H(T,w;t))\le30030$.
\end{theorem}
\begin{proof}
The independence obstruction excludes even $t$. For odd $t$ take an even start by signed reflection. Use $t_0=1$ when $t=1$, otherwise a minimum-leaf three-edge seed on the subinterval beginning $t-3$ labels later. Prepend those earlier labels at the end.

When $j=k-1$, $p$ is a largest target among the $k$ arms at the root. First label them with the connector prefix terminal at the largest odd label. For $k=3$ this is the three-arm central completion in Theorem~\ref{thm:complete-three-track-root}; for its unit-arm case use type $B$ of Lemma~\ref{lem:branching-triangle-seeds} and its completion lemma, fixing a unit side rather than the connector. For $k=4$ use the four-arm central completion in Theorem~\ref{thm:four-arm-center-complete}; for its unit-arm case use the connector-zero type $U$ construction of Theorem~\ref{thm:four-leaf-short-complete}. These completions put the last, largest variable arm at the maximum, since their final step is consecutive growth or the ordered two-track exit. A minimum-leaf unit-tail construction, when used, may be shifted two labels and extended to a three-edge minimum-leaf tail. At the connector maximum apply the stem-two fork theorem (Theorem~\ref{thm:triangular-rooted-fork-extension}) if the second branch has degree three, or the three-arm graft of Corollary~\ref{cor:four-leaf-local-graft} if it has degree four. These add the remaining two connector triangles and all exterior arms at the second branch.

Assume $j\le k-2$. First, in the exact short-middle cases of Lemma~\ref{lem:mixed-degree-prefixes}, the connector already has length $p$, all shorter sides are complete, and the remaining side increments are positive and ordered (the prefixes are nonincreasing and at most $p$). The two-port openings of Theorems~\ref{thm:arbitrary-two-three-transition} and~\ref{thm:arbitrary-two-four-opening}, or the canonical three-to-four opening of Theorem~\ref{thm:ordered-three-four-opening}, respectively, supply all the remaining lengths from the prescribed ports. Thus we may henceforth assume these exact short-middle cases do not occur.

Use the appropriate prefix of Lemma~\ref{lem:mixed-degree-prefixes}, taking $m$ to be the number of the first $j$ targets at most six. The seed representatives satisfy the required size inequalities. In detail, if a first long target is $A_{m+1}$, then $r_1\le R_1\le A_{m+1}$. For each subsequent target the integer $A_{m+i}-A_{m+i-1}+r_{i-1}$ is at least $r_{i-1}$ and has residue $R_i$, so $r_i$ is at most this integer. Likewise if a preceding long target $A_j$ is present, the integer $p-A_j+r_l$ is at least $r_l$ and has residue $P_0$, yielding $p_0\le p-A_j+r_l-\delta$. Thus the needed increments of the long completed arms followed by the connector are ordered nonnegative multiples of three. If no preceding long target is present, $p_0=P_0\le p$ in all the indicated regimes.

Grow the $k-m$ active tracks equally by the first increment (if there is a preceding long arm), retire the completed arm, and continue successively retiring the other preceding long arms. The four-track and three-track relations are nested down to the two-track state, so every step is allowed. Each continued track grows by the same cumulative amount. The connector has not yet reached length $p$ unless its increment equals that of the last retired arm. The remaining cumulative growth needed on it and the longer sides is a nonnegative multiple of three; the state is still valid. The side prefixes after the full growth have lengths $v_i+(p-p_0)$, where $v_i$ were their initial lengths, nonincreasing and at most $p_0$. Hence all remaining side increments are positive and nondecreasing in the order of their ports, since their target lengths strictly exceed $p$.

If the final number of active tracks is two, grow both equally to the connector length $p$, using the block $(3,3)$. Then apply Theorem~\ref{thm:arbitrary-two-three-transition} (second branch degree three) or Theorem~\ref{thm:arbitrary-two-four-opening} (second branch degree four), with two stem triangles from the lower port and the remaining side increment from the upper port. The final number of active tracks is two precisely in the indicated cases $k=3,j=1$ and $k=4,j=2$.

If $k=4,j=1$, there are three active tracks at the end. When a preceding long arm is retired, the subtracted $\delta=3$ ensures at least one further equal three-track block remains. When the earlier side was fixed short, the inequality $p\ge7$ similarly gives $p-p_0\ge3$. Thus the final three-track state is canonical by Lemma~\ref{lem:residue-three-track}. The ordered opening of Theorem~\ref{thm:ordered-three-four-opening} adds the remaining two connector triangles, the two new branch arms, and both residual side increments.

Finally if $j=0$, the connector is the first of the initial $k$ tracks. Since $p\ge7$ for $k=3$ and $p\ge10$ for $k=4$, and $p_0\in\{4,5,6\}$ agrees with $p$ modulo three, $p-p_0\ge3$ or $6$, respectively. Use the routed opening of Theorem~\ref{thm:routed-five-opening}, with $h=(p-p_0)/3$. The stem length is $3h+2$, exactly the remaining connector length, and each continuing side increment before this extension is at least $3h+1$. They are nondecreasing because the initial side prefixes are nonincreasing. If a new branch arm is at most nine, the small-length requirement of the routed theorem holds. Otherwise the remaining first side length after the common growth is $A_1-(v_1+p-p_0)\le A_1-p+P_0-1\le9$ by the stated condition. The routed three-to-five opening treats a degree-four second branch and the four-to-five opening a degree-three second branch. This completes the stated shortest-connector regime.

In particular, with an exterior arm of length at most nine at the second branch, every possible $j$ is covered for $c\ge12$ (or $c\ge9$ for the degree-three root). Every extension uses precisely its new contiguous labels and leaves the plain path unchanged. When $t\ge3$ prepend the earlier consecutive labels to its minimum leaf. The supported edge differences and residue choices give at most $30030$ templates including signed reflection, and the universal lower bound is Proposition~\ref{prop:triangular-branch-template-lower}.
\end{proof}

The selectable interface and routing theorem cover two different possible increases in the number of active tracks. The middle and longest connector cases above are unrestricted in exterior lengths within their connector-length regimes. The shortest-connector case uses the selectable opening with at least one short residual or new arm. Removing that minimum-length restriction, resolving the remaining short connectors, and treating connector-interior and exterior-interior roots of this mixed-degree topology require further constructions.

\subsection{An unrestricted five-arm opening and the long mixed-degree classification}

A five-terminal configuration need not already belong to the nested recurrent relation in order to start a long simultaneous extension. It is enough that one equal-growth block brings it into that relation. This distinction is useful for the completed-first-arm seeds: although their last four terminals have the recurrent state, a first terminal that was not previously required to continue can sometimes be made active again. The extra block must be paid for by the remaining length of that arm.

\begin{lemma}[One-block access to the five-track relation]\label{lem:five-track-entry-extension}
For each boundary residue $j\equiv4\pmod6$ modulo $210$, let $M_j$ be the three-offset relation of Lemma~\ref{lem:residue-five-track}. There are additional sets $M'_j$, disjoint from $M_j$, with $\sum_j |M'_j|=5011$, such that for every $(x,y,z)\in M'_j$ and every boundary $b\equiv j\pmod{210}$, the terminals with offsets $(x,y,z,-3,-1)$ admit an ordered block of three triangles on each of the five tracks. It uses exactly the next thirty labels and has final state in $M_{(j+30)\bmod210}$. All new edge differences are supported on $2,3,5,7$.
\end{lemma}
\begin{proof}
The sets and transitions are given by the records of \texttt{five\_track\_entry\_extension.json}. Each record has the five old odd offsets followed by three new odd offsets along each successive track, and the fifteen even offsets for their triangle third vertices. Its three output offsets specify the new relation at the boundary thirty labels later. The independent checker \texttt{verify\_all\_active\_opening.py} tests distinctness and negativity of the old offsets, the required new offset permutations, every edge difference and gcd at the boundary residue, and membership of the output in the recurrent relation. It also tests disjointness of the extra input triples from that relation. There are $5011$ distinct input records, with $45$ edges in each. Since the edge differences have no prime factors outside $2,3,5,7$, all these tests hold for every boundary in the corresponding residue class modulo $210$.
\end{proof}

The extra input states need not have the nesting property. They are used only when every active arm has at least three triangles still to be added, so that the following equal-growth block moves all of them into the ordinary relation before any retirement.

\begin{lemma}[All-active selectable opening seeds]\label{lem:all-active-selectable-seeds}
Use either opening shape $P_3$ or $P_4$ of Lemma~\ref{lem:selectable-five-opening-seeds}, with any subset of marked continuing indices of the appropriate cardinality. Given
\[
 R_0\in\{10,11,12\},\qquad S_0,U_0\in\{4,5,6\},
\]
and any even start $a\equiv1\pmod3$, one can select the input state from $B^{(3)}_{a\bmod210}$ or $B^{(4)}_{a\bmod210}$, respectively, and a seed with five positive lengths $(r,s,u,v,w)$ satisfying
\[
\begin{split}
 r&\le R_0,\quad r\equiv R_0\pmod3,\\
 s&\le r+((S_0-r)\bmod3),\quad s\equiv S_0\pmod3,\\
 u&\le s+((U_0-s)\bmod3),\quad u\equiv U_0\pmod3,\\
 1&\le w\le v\le u,\qquad w\le u-3.
\end{split}
\]
At the next boundary $b=a+2(2+r+s+u+v+w)\equiv1\pmod3$, the last two terminal offsets are $-3,-1$. The ordered first three offsets belong to $M_{b\bmod210}$ if $r=R_0$, and to $M_{b\bmod210}\cup M'_{b\bmod210}$ if $r\le R_0-3$. The new labels form precisely the required consecutive interval, every original vertex has an odd label, and the new edge differences are supported on primes at most thirteen.
\end{lemma}
\begin{proof}
There are $2\binom{5}{2}\cdot3^3=540$ groups, since the continuation marks have size two in $P_3$ and size three in $P_4$. Two sources of templates suffice. First, reconsider those completed-first-arm (four-active) records of \texttt{routed\_opening\_templates.jsonl.gz} whose first length is between four and nine. The first length is congruent to one of $10,11,12$ modulo three, and the second and third lengths must satisfy the displayed bounds. These records are used only if their actual first three terminal offsets pass the new five-track entry test. Second, the new file \texttt{all\_active\_opening\_templates.jsonl.gz} supplies additional seeds with the same vertex order and length conditions.
  
The independent checker derives the $540$ groups from the residue representatives and all marked subsets, not from the search output. It reconstructs both opening shapes, verifies the new-label permutations and the exact old-terminal order, and checks the input state against the selectable sets of Lemma~\ref{lem:three-four-routing}. For each template it calculates the valid mask modulo $30030$ by checking every new edge against its smooth prime support and gcd condition, and the three terminal offsets against the required relation at the actual next boundary. In particular it permits the extra entry relation only when $r\le R_0-3$. The union of the valid masks, over the rechecked earlier seeds and additional records in each group, contains all $5005$ even starts congruent to one modulo three in a full period. The relations have period $210$, a divisor of $30030$, proving the assertion for arbitrary starts.
\end{proof}

\begin{theorem}[Unrestricted selectable and routed five-arm branching extensions]\label{thm:unrestricted-routed-five-opening}
Theorem~\ref{thm:routed-five-opening} holds without its minimum-length restriction. In particular, for any five positive variable-arm lengths in $P_3$ or $P_4$, with the continuing lengths nondecreasing in their old port order, there is a selectable input state at every even start $a\equiv1\pmod3$ that admits the complete extension. From any ordinary three- or four-track state the routed stem may have length $3h+2$, with $h\ge1$ or $h\ge2$, respectively, and the continuing lengths need only be nondecreasing and at least $3h+1$; the new branch arms may have arbitrary positive lengths. Every extension preserves the previous labels, uses exactly the next two labels for each new triangle, and has new edge differences supported on primes at most thirteen.
\end{theorem}
\begin{proof}
For the selectable two-stem opening, sort the five lengths as $A_1\le\cdots\le A_5$, preserving the identity and relative order of the continuing arms. If $A_1\le9$, Theorem~\ref{thm:routed-five-opening} applies. Otherwise choose $R_0\in\{10,11,12\}$ congruent to $A_1$ modulo three, and choose $S_0,U_0\in\{4,5,6\}$ congruent to $A_2,A_3$. Use Lemma~\ref{lem:all-active-selectable-seeds}. Since $R_0\le A_1$, we have $r\le A_1$. The integer $A_2-A_1+r$ is at least $r$ and has residue $S_0$, whence $s\le A_2-A_1+r$. Likewise $u\le A_3-A_2+s$. Consequently the increments
\[
 L_1=A_1-r,\quad L_2=A_2-s,\quad L_3=A_3-u,\quad
 L_4=A_4-v,\quad L_5=A_5-w
\]
are ordered and nonnegative, the first three divisible by three, and $L_5-L_3\ge3$. All five seed lengths fit, irrespective of which indices are marked. If the seed is in the ordinary recurrent relation, apply Theorem~\ref{thm:five-track-retirement} directly. Otherwise $r\le R_0-3\le A_1-3$, so every increment is at least three. By Lemma~\ref{lem:five-track-entry-extension} first append three triangles to each track, reaching the recurrent relation. The decremented increments $L_i-3$ satisfy exactly the same retirement hypotheses. Apply Theorem~\ref{thm:five-track-retirement} to them. This proves the selectable opening without length restrictions.

For an arbitrary initial three- or four-track state, first use recurrent equal-growth blocks and then the one- or two-block route of Lemma~\ref{lem:three-four-routing}, precisely as in Theorem~\ref{thm:routed-five-opening}. The terminal boundary is determined by the common growth $3h$, and at that boundary the first part of the present theorem applies to all five positive residual or new lengths. The continuing ports retain their order. The two additional connector triangles and all residual lengths therefore have the prescribed labels, and no old labeling is changed.
\end{proof}

\begin{corollary}[Unrestricted long mixed-degree branch roots]\label{cor:unrestricted-mixed-degree-branch-roots}
Let $T$ be a tree with one degree-three vertex, one degree-four vertex and no other vertices of degree greater than two. Let their distance be $c$ and attach a positive plain path of length $t$ at either branching vertex $w$. If $\deg_T(w)=3$ and $c\ge9$, or if $\deg_T(w)=4$ and $c\ge12$, then, without any condition on the exterior-arm lengths,
\[
 H(T,w;t)\text{ is uniformly prime}\quad\Longleftrightarrow\quad t\text{ is odd}.
\]
In the positive cases $4\le\tau(H(T,w;t))\le30030$. More generally the shortest-connector regime $j=0$ of Theorem~\ref{thm:mixed-degree-long-branch-roots} holds for $p\ge7$ when $k=3$ or $p\ge10$ when $k=4$, without the additional length condition there.
\end{corollary}
\begin{proof}
In the notation of Theorem~\ref{thm:mixed-degree-long-branch-roots}, the case $j\ge1$ is already unrestricted in the indicated connector ranges. For $j=0$, the prefix of Lemma~\ref{lem:mixed-degree-prefixes} gives $p_0=P_0\in\{4,5,6\}$ and the indicated ordinary entry state, with all initial side lengths in nonincreasing order and at most $p_0$. The common connector growth is $p-p_0=3h$ with $h\ge1$ for $k=3$ or $h\ge2$ for $k=4$. Every side target exceeds $p$, so its continuing increment is at least $3h+1$, and the continuing increments are nondecreasing. Theorem~\ref{thm:unrestricted-routed-five-opening} gives the remaining two connector triangles and every exterior-arm increment without further length restrictions. The signed reflection, one- or three-edge tail seed and prepending argument of the earlier theorem give all odd positive tails and the same template bound. The triangular independence obstruction excludes even tails and Proposition~\ref{prop:triangular-branch-template-lower} supplies the lower bound.
\end{proof}

Thus all branch-root placements with sufficiently long connectors are settled for this mixed-degree topology. Shorter connectors outside the preceding regimes and the two kinds of interior-root placement require separate constructions.

\subsection{Complete mixed-degree classification at the branching vertices}

A selectable opening can be used at a branching vertex without a long preliminary routing interval, provided the initial root prefix is sufficiently flexible. The length profile of that prefix must be fixed before selecting its terminal labels: allowing the profile to change arbitrarily with the input state of the opening would also change the lengths still to be added. The next two lemmas provide this compatibility.

\begin{lemma}[One-block transfer between selectable four-track families]\label{lem:selectable-four-step}
For each $j\equiv4\pmod6$ modulo $210$ and each specified state in $B^{(4)}_{(j+24)\bmod210}$, some state of $B^{(4)}_j$ admits an ordered block of three triangles on each of the four tracks, using exactly the next twenty-four labels, with the specified output. Every new difference is supported on $2,3,5,7$.
\end{lemma}
\begin{proof}
Use the records in \texttt{short\_mixed\_selectable\_step.json}. These give one incoming ordered block for each of the $639$ target states, counting the boundary residue as part of the state. Each block gives the four old offsets followed by three new odd offsets on each track, and the twelve even offsets of the triangle third vertices. The checker \texttt{verify\_short\_mixed.py} verifies both selectable-state memberships, the entire offset permutations, the four output positions, and all $36$ edge differences and gcd conditions of every block. Thus every required target has a predecessor in the selectable family. The support divides the period $210$, so the block works at every boundary in the corresponding residue class. This is a surjectivity statement for a selectable input, not a claim that every input reaches every output in one block.
\end{proof}

For the root-prefix construction, let $k=3$ or $4$ be the degree of the first branch and let $A_1\le\cdots\le A_{k-1}$ be its exterior lengths. Reserve two triangles of the connector, writing $p=c-2\ge0$. Mark as short the first $m$ exterior arms of lengths at most six. We allow some of these short arms to be left active rather than completed if their lengths permit a positive remainder. For the plain tail initially take length $t_0=1$ or $3$.

\begin{lemma}[Short reserved-connector prefixes]\label{lem:short-mixed-prefixes}
For a new root with exterior lengths $A_1,\ldots,A_{k-1}$ and connector prefix of length $p$, the following constructions are available on even-start intervals, with all original vertices odd-labeled and all differences supported on primes at most thirteen. The tail has length $t_0=1$ or $3$, and for $t_0=3$ the plain leaf has the minimum label.

\begin{enumerate}
\item If $m=0$, take $0\le p\le6$ for $k=3$ or $0\le p\le7$ for $k=4$. Choose the near-side prefix lengths
\[
 6\ge v_1\ge\cdots\ge v_{k-1}\ge1
\]
and let $b=a+2(p+\sum_i v_i)+t_0+1$ be the next boundary, with $b\equiv1\pmod3$. The \emph{same length profile} admits a labeling for every specified state of $B^{(k)}_{b\bmod210}$, with the connector terminal first, followed by the side terminals. For $k=4,p=5$ there is also a version with every $v_i\le5$. These assertions hold at all even starts if $p>0$. For $p=0$ they hold outside the following sets of even start residues modulo $30030$:
\[
\begin{array}{c|c|l}
k&t_0&\mathcal U_{k,t_0}\\\hline
3&1&\{0\}\\
3&3&\varnothing\\
4&1&\{0,4992\}\\
4&3&\{384,5988,15014,21426,24474\}.
\end{array}
\]
\item If $m\ge1$, suppose $0\le p\le2$, or $3\le p\le5$ with $A_1>p$. For $1\le p\le2$ omit the already covered case $m=k-1,A_{k-1}\le p$. One may complete the first $r$ near sides, with $1\le r\le m$, and take positive prefix lengths $v_i<A_i$ for the remaining sides, with $6\ge v_{r+1}\ge\cdots\ge v_{k-1}\ge1$. The connector terminal is first among the $k-r$ active terminals. For one active terminal its label is the odd maximum. For two or three active terminals take $b\equiv1\pmod3$ and the ordinary two-port or canonical three-port state, respectively. All even starts are covered for $p>0$. For $p=0,m<k-1$ the only possible exceptional even start residue is $0$ when $t_0=1$; there is no exception for $t_0=3$. Write $\mathcal V_{k,1}=\{0\}$ and $\mathcal V_{k,3}=\varnothing$.

For $p=0,m=k-1$ write $\mathcal W_{k,t_0;A_1,\ldots,A_{k-1}}$ for the complement, among the even residues modulo $30030$, of the valid masks of the prescribed prefix records. These finite sets will be treated separately below.
\end{enumerate}
For $p=0$ the connector terminal is the root itself, with no connector triangle yet added.
\end{lemma}
\begin{proof}
The file \texttt{short\_mixed\_prefixes.jsonl.gz} contains the finite prefixes. In each record the odd list follows the root, the completed sides, the connector prefix, the remaining side prefixes and the plain path; the even list follows the same triangle order and the alternating plain path. The checker reconstructs the full graph, verifies the exact offset permutations and minimum-leaf condition, and checks all edges against the gcd masks and prime support.

For part 1 it groups records by their actual length profiles, and for each profile and even start residue modulo $210$ intersects the valid masks of \emph{all} specified selectable states at the corresponding next boundary. It then takes the union over length profiles. In particular, the choice of one profile at a start assures that every target state can be used with that profile. The restricted version at $p=5$ is checked with the smaller length bound. For part 2 it enumerates the fixed short-side lengths and allowable numbers $r$, tests their exact completions and the indicated upper bounds on the remaining prefixes, and verifies their prescribed terminal states at the actual next boundary. For a long side the lower bound $A_i\ge7$ makes every prefix length at most six strictly smaller than its target. If a fixed short side is not completed, its prefix is strictly smaller than its fixed target. There are $832$ independent prefix groups in all. The mask unions give all positive-$p$ assertions and the listed complements or upper bounds on complements at $p=0$. The states have period $210$, and every edge difference is supported on primes dividing $30030$, so the verification covers all integer starts.
\end{proof}

The exceptional two-edge connectors can be handled directly. Adjacent branches also have a direct construction, with no need to split the interval into a root prefix and an opening. We describe the seeds and their completion together.

\begin{lemma}[Direct short mixed-degree cores]\label{lem:direct-short-mixed}
For a root branch of degree $k=3,4$, take a connector of length $c=1$ or $2$ and five exterior arms of arbitrary positive lengths, with $k-1$ arms at the root and $6-k$ at the second branch. Sort the five lengths and mark the near-arm indices. The following nominal even start residues $a$ are covered:
\begin{enumerate}
\item For $c=1$, all even starts.
\item For $c=2$ with all near lengths at least seven, the residues in $\mathcal U_{k,t_0}$; with at least one near length at least seven, the residues in $\mathcal V_{k,t_0}$.
\item For $c=2$ with all near lengths at most six, the residues in $\mathcal W_{k,t_0;A_1,\ldots,A_{k-1}}$.
\end{enumerate}
For $t_0=1$ there is a labeling with a unit plain tail on an interval starting at $a$. For $t_0=3$ there is either a labeling with a three-edge minimum-leaf tail at $a$, or both a three-edge free-leaf labeling at $a$ and a five-edge minimum-leaf labeling at $a-2$. All original vertices have odd labels and all differences are supported on primes at most thirteen.
\end{lemma}
\begin{proof}
For the first two assertions use the five-variable regimes 0--5 of Lemma~\ref{lem:five-track-seeds}, with the following two relaxations. In regime 2 take $1\le w\le\min(v,2)$ and $v\le5$ for the last two seed lengths $(v,w)$. In regime 5 allow the seed with first length $r\le R_0-3$ to end in the enlarged relation $M_b\cup M'_b$ of Lemma~\ref{lem:five-track-entry-extension}; when $r=R_0$ require the ordinary relation. Here $R_0$ is the first residue representative from $\{7,8,9\}$. The new-root seed consists of the connector, the listed five arms at their marked origins and the indicated plain tail. The terminal constraints refer to the ordered list of variable arms as before. Permuting equal fixed target lengths together with their marks has no effect on the shape; thus in regimes 0--3 it suffices to put marked arms first among equal fixed lengths. The later groups test every marked subset.

For $c=1$ many of the seeds come from the previous configuration $J$ of Lemma~\ref{lem:five-track-seeds}, which has the same single connector triangle and five arms, just one of them at the root. Keep the labels of the connector, plain path and all internal arm vertices, and reassign the origin of the first triangle of each arm according to its mark. Of the three edges of that triangle only the two incident to the old origin change; the edge between its two other vertices stays unchanged. Check all common edges and the two possible origin-edge pairs separately. The required masks for any marked subset are obtained by intersecting the appropriate origin masks with the common mask and the output-state conditions. This is merely a source of templates: no labeling is used at a residue unless all edges of the reassigned graph pass the actual test.

The file \texttt{short\_mixed\_direct.jsonl.gz} supplies additional records in the groups not exhausted by those masks, and the two-edge fallback records. In the latter case the checker requires all residues in $\mathcal U_{k,t_0}$ when no marked index has a fixed short target in the group, and all residues in $\mathcal V_{k,t_0}$ when some marked index is not fixed short. These requirements include every case in part 2, because a target at least seven cannot be a fixed length in regimes 0--4. The checker derives the $19832$ adjacent-connector groups from the length regimes, near-mark subsets, tail lengths and boundary congruences, and derives the required two-edge groups from the complements in Lemma~\ref{lem:short-mixed-prefixes}. It independently reconstructs the labeling permutations, the common and origin edges, the tail condition, the output state and all valid gcd masks. In each required group these masks cover the whole required set of residues. Any uncovered minimum-leaf three-tail residue is covered both by the free-leaf three-tail records and, after translating the start by $-2$, by the minimum-leaf five-tail records. The latter group has two more labels and hence the same eventual boundary; the same length profile and terminal conditions apply.

To complete these five-variable seeds, use successive retirement as in Theorem~\ref{thm:five-arm-local-completion}. In regime 2 the two remaining increments are ordered and nonnegative, and the last is at least three; the first may now be zero, which is permitted in Lemma~\ref{lem:two-track-short-exit}. In regime 3 grow the last three arms to completion of the first active arm, then take the two-track exit. In regime 4 the residue inequalities give the hypotheses of Theorem~\ref{thm:four-track-retirement}. In regime 5 the inequalities give ordered nonnegative increments, first three divisible by three and fifth at least three greater than the third. At an extra entry in $M'_b$ the first increment is at least three since $A_1\ge R_0\ge r+3$. Thus first grow all five tracks by three, reaching the ordinary relation at the new boundary by the one-block entry lemma, and then apply Theorem~\ref{thm:five-track-retirement} to the decremented increments. At an ordinary entry apply that theorem directly. All these operations preserve the specified arm origins and the plain path.

For part 3 the short near arms are completed in the seed together with the two connector triangles. Only the $K=6-k$ far arms have variable lengths, where $K=2$ or $3$. Use the following finite groups on their sorted targets.
\begin{enumerate}
\item If the largest is at most four, take the exact far lengths.
\item If all but the last are at most four and the last is at least five, complete the first $K-1$ and take a last prefix at most five at the odd maximum.
\item If $K=2$ and both targets are at least five, or $K=3$ and the first target is at most four while the second is at least five, complete the first $K-2$ (if any), choose last two lengths $(u,v)$ with $1\le v\le\min(u,2)$, $u\le4$, and prescribe the two-port state at $b\equiv1\pmod3$.
\item If $K=3$ and the first target $R\ge5$, take $R_0\in\{5,6,7\}$ congruent to $R$ modulo three. Choose $4\le r\le R_0$, $r\equiv R_0\pmod3$, and last two lengths $1\le v\le u\le r$, $v\le r-3$, with the three-track entry state at $b\equiv1\pmod3$.
\end{enumerate}
The file \texttt{short\_mixed\_fixed.jsonl.gz} supplies these groups. The order of the odd list is the new root, the completed near arms, connector, far arms and plain path; the even list follows the triangle order and the plain path. The independent checker derives their required start sets from the $\mathcal W$ complements, verifies every labeling and its mask, including the terminal and tail constraints, and verifies full coverage of the required sets. In the first two regimes the labeling is complete or consecutive extension suffices. In the two-port regime the residuals are ordered, the last at least three. In the three-port regime grow the three arms by $R-r$, retire the now completed arm and apply the two-track exit; its last residual is at least three since $v\le r-3$, and the other is nonnegative and at most it. All subsequent labels are consecutive intervals of new labels and all introductions meet the stated support bound.
\end{proof}

\begin{theorem}[Complete mixed-degree classification at both branching vertices]\label{thm:all-mixed-branch-roots}
Let $T$ be any tree with exactly one degree-three vertex, exactly one degree-four vertex and all other degrees at most two. For either of its two branching vertices $w$, every connector length $c\ge1$, every choice of positive exterior-arm lengths and every positive plain-tail length $t$,
\[
 H(T,w;t)\text{ is uniformly prime}\quad\Longleftrightarrow\quad t\text{ is odd}.
\]
Equivalently, in this family the independence condition $\alpha(H(T,w;t))\ge\lceil|V(H(T,w;t))|/2\rceil$ characterizes uniform primality. In all positive cases $4\le\tau(H(T,w;t))\le30030$.
\end{theorem}
\begin{proof}
The triangular-block independence obstruction excludes even tails. For an odd tail, by signed reflection take an even interval start $a_*$. Use nominal tail $t_0=1$ and $a=a_*$ when $t=1$; otherwise set $t_0=3$ and $a=a_*+t-3$. A three-edge minimum-leaf construction permits prepending the remaining $t-3$ consecutive labels. If the construction instead supplies the free-leaf three-tail and the minimum-leaf five-tail alternatives, use the former when $t=3$ and the latter starting at $a-2$ when $t\ge5$, then prepend $t-5$ labels.

For $c=1$ apply Lemma~\ref{lem:direct-short-mixed}. Suppose $c\ge2$ and put $p=c-2$, $k=\deg_T(w)$. The regimes of Theorem~\ref{thm:mixed-degree-long-branch-roots} and Corollary~\ref{cor:unrestricted-mixed-degree-branch-roots} cover the longest and middle cases with $p\ge3$, the case in which every near side is at most $p$ when $p\ge1$, and all sufficiently long connectors. It remains to treat $p=0,1,2$, and the shortest-connector case $A_1>p$ with $3\le p\le6$ for $k=3$ or $3\le p\le9$ for $k=4$.

If at least one near side is at most six, use part 2 of Lemma~\ref{lem:short-mixed-prefixes} in the indicated range. It completes the first $r$ sides, and all active side increments are positive and ordered, because the targets are nondecreasing and their prefixes are nonincreasing. If one terminal remains, use the stem-two fork extension (Theorem~\ref{thm:triangular-rooted-fork-extension}) for a degree-three second branch, or the three-arm graft (Corollary~\ref{cor:four-leaf-local-graft}) for degree four. If two terminals remain, use the two-to-three or two-to-four opening of Theorems~\ref{thm:arbitrary-two-three-transition} and~\ref{thm:arbitrary-two-four-opening}, as appropriate. If three terminals remain then $k=4,r=1$ and the canonical three-to-four opening of Theorem~\ref{thm:ordered-three-four-opening} applies. These add the reserved two connector triangles and all remaining side and far-arm increments. If the prefix is unavailable at $p=0$, the appropriate $\mathcal V$ or $\mathcal W$ fallback of Lemma~\ref{lem:direct-short-mixed} completes the whole graph instead.

If all near sides are at least seven, first consider $p\le6$ for $k=3$ or $p\le7$ for $k=4$. Choose the common length profile from part 1 of Lemma~\ref{lem:short-mixed-prefixes}. The continuing near increments are positive and ordered, and their values and the boundary $b$ are already determined by that profile. Apply the selectable part of Theorem~\ref{thm:unrestricted-routed-five-opening} to those increments and the arbitrary far-arm lengths. Select the initial prefix labeling with exactly the returned state, possible by the full-profile property. This concatenates two compatible labelings. At $p=0$ any omitted residue is handled by the $\mathcal U$ fallback of Lemma~\ref{lem:direct-short-mixed}.

The only remaining positive-$p$ possibilities in this shortest-connector case are $k=4,p=8,9$. Use the selectable prefix with connector length $p-3=5,6$, respectively, and near prefixes at most $p-3$. After three more triangles on each of its four tracks, the connector prefix is $p$ and the continuing increments are still positive, since every near target exceeds $p$. Their order is preserved. At this eventual boundary choose the selectable state for the unrestricted five-arm opening. Lemma~\ref{lem:selectable-four-step} gives an incoming equal-growth block from a selectable state at the earlier boundary. The root prefix has the common profile for every such state, so it can be chosen to enter that block. The block and opening supply exactly the remaining lengths.

All constructed labelings use precisely the full interval and leave the plain path available for the stated prepending operation. The support period and signed reflection give the upper bound on $\tau$, while Proposition~\ref{prop:triangular-branch-template-lower} gives its lower bound. The odd-tail independent set is given by all triangle third vertices and alternating plain-path vertices, of the required half-order size. Together with the even-tail obstruction this proves the independence equivalence.
\end{proof}

The mixed-degree five-leaf topology is therefore completely classified when the plain path is attached at a branching vertex. Connector-interior and exterior-interior attachments still require separate constructions.

\subsection{A finite distance reduction for mixed-degree connector-interior roots}

We now place the plain-tail root strictly between the degree-three and degree-four branching vertices. As in the double-fork construction, it is useful to reach one branch while reserving the last two triangles of the chain toward the other. The degrees of the two branches are allowed to be interchanged.

For $k=3$ or $4$, distinguish the following initial configurations, in which the first branch has degree $k$.
\begin{enumerate}
\item[\(F_k\).] At an even boundary $a\equiv1\pmod3$ the preceding interval has two distinct specified terminals $a-3,a-1$. A stem of two triangles from the lower terminal reaches the first branch. Its $k-1$ near exterior arms have lengths $A_1\le\cdots\le A_{k-1}$. The chain to the second branch starts at the upper terminal, and its remaining length is $c$.
\item[\(J_k\).] A new root on an even-start interval has a plain tail of length $t_0=1$ or $3$. A stem of one triangle from this root reaches the first branch, with the same near exterior lengths. The chain to the second branch starts at the new root and has length $c$.
\end{enumerate}
The second branch has degree $7-k$ and $6-k$ far exterior arms. In configuration $F_k$ there is no new plain tail; put $t_0=0$ for its seed records. Write $p=c-2$ for the reserved connector prefix. It is an arm from the upper old terminal or the new root, rather than an arm from the first branching vertex. This difference in origins is important to the initial seed conditions.

\begin{lemma}[Mixed-degree staggered connector prefixes]\label{lem:mixed-interior-prefixes}
In either $F_k$ or $J_k$, the following prefixes exist. They preserve the previous labeling if present, label all original vertices by odd integers, and use differences supported on primes at most thirteen. For $t_0=3$ the plain leaf has the minimum label.
\begin{enumerate}
\item For $2\le p\le6$ and all near targets at least seven, choose near-prefix lengths $6\ge v_1\ge\cdots\ge v_{k-1}\ge1$ and take the connector prefix exactly $p$. At the next boundary $b\equiv1\pmod3$, the same length profile admits every specified state of $B^{(k)}_{b\bmod210}$, with the connector first.
\item For $k=4$ and $p_0\in\{4,5,6\}$, one can choose a common profile of near prefixes $p_0\ge v_1\ge v_2\ge v_3\ge1$ with connector prefix $p_0$, at a boundary $b\equiv1\pmod3$. For every specified state of $B^{(4)}_{(b+24)\bmod210}$, there is a labeling of this profile ending at a state of $B^{(4)}_{b\bmod210}$ from which a block of three triangles on each of the four tracks reaches the specified state. The preliminary profile is independent of the required final state; the initial state and subsequent block may depend on it.
\item For $2\le p\le6$ with $m\ge1$ near targets at most six, complete the first $r$ near arms for a choice $1\le r\le m$. Leave every other near side with positive prefix length strictly below its target, in nonincreasing order and at most six. Take the connector prefix $p$ exactly. The first of the $k-r$ active terminals is the connector. If one remains, it is the odd maximum; if two or three remain, they have the two-port or canonical three-port state at $b\equiv1\pmod3$. For $p\ge5$ the case $m=k-1$, $A_{k-1}\le p$ is omitted here.
\item For a connector target $p\ge7$, let $j\le k-2$ be the number of near targets at most $p$ and $m$ the number of those $j$ targets at most six. Use the ordered prefix length groups of Lemma~\ref{lem:mixed-degree-prefixes}, with connector in position $j+1$, but with the initial geometry $F_k$ or $J_k$. Specifically, complete the first $m$ sides. Use representatives $R_1\in\{7,8,9\}$, $R_i\in\{4,5,6\}$ for the next $l=j-m$ side targets and $P_0\in\{4,5,6\}$ for $p$. Choose lengths $r_i$ congruent to $R_i$, with
\[
 4\le r_1\le R_1,\qquad
 4\le r_i\le r_{i-1}+((R_i-r_{i-1})\bmod3).
\]
If $l=0$ choose connector prefix $p_0=P_0$. If $l>0$ choose $p_0\equiv P_0\pmod3$ with
\[
 4\le p_0\le r_l+((P_0-r_l)\bmod3)-\delta,
 \qquad
 \delta=\begin{cases}3& k=4,\ j=1,\\0&\text{otherwise}.\end{cases}
\]
All later side prefixes are nonincreasing between one and $p_0$. The last $k-m$ terminals have the ordinary nested entry state at $b\equiv1\pmod3$.
\end{enumerate}
\end{lemma}
\begin{proof}
In the finite certificate \texttt{mixed\_interior\_prefixes.jsonl.gz}, the odd list begins with the two old terminals in $F_k$, or the new root in $J_k$. It follows the first stem, then the ordered prefix arms (connector at its indicated index), and then the plain path in $J_k$. The even list gives the third vertices of the triangles in the same order, followed by the even plain-path offsets. Write $n$ for the number of new labels; in $F_k$ this is twice the number of new triangles, and in $J_k$ it includes $t_0+1$ further labels for the root and plain tail.

For part 1 the independent checker \texttt{verify\_mixed\_interior.py} reconstructs every seed graph and tests the full label permutations, old labels where present, minimum leaf and edge gcd masks. It groups valid masks by their length profiles and output states, intersects all required selectable-state masks for each fixed profile at each boundary residue, and takes the union over profiles. This proves the common-profile property, rather than just a union of possibly different profiles for different states.

For part 2 let $\mathcal D_b(Y)$ denote the set of selectable predecessor states at boundary residue $b$ having a certified one-block transition to $Y\in B^{(4)}_{(b+24)\bmod210}$. The file \texttt{mixed\_interior\_}\allowbreak\texttt{selectable\_steps.json} gives $10996$ such transitions. The checker verifies old and new state membership, the permutations of the twenty-four new labels, terminal positions, and every edge gcd and support condition modulo $210$. For each bounded prefix profile and each desired output $Y$, the valid start mask is the union of the prefix masks for the states in $\mathcal D_b(Y)$. Intersect these unions over all desired $Y$, then take the union over bounded profiles. The full required class is covered. Thus even a profile that does not admit every selectable state at its first boundary may suffice.

For parts 3 and 4 the checker derives the required finite groups from the fixed short lengths and residue representatives, verifies the length conditions, exact old labels, boundary and output states, and the union of actual edge masks. In part 3, using seven as the smallest unknown long target suffices for the strict prefix inequalities. In part 4 the connector appears at the same specified position in every candidate profile. The group requirements for $F_k$ use only even starts congruent to one modulo three, while those for $J_k$ use all even starts, with the congruence classes split where required. Each group covers its entire class modulo $30030$, including the common-profile and one-block requirements. The state period $210$ divides $30030$, and all edge differences use only the indicated primes. This establishes the assertions on every integer start.
\end{proof}

\begin{theorem}[Mixed-degree completion with a reserved connector of length at least four]\label{thm:mixed-reserved-connector}
In $F_k$ and $J_k$, with either $k=3$ or $4$, suppose $c\ge4$. There is a complete labeling for arbitrary positive near and far exterior-arm lengths. In $F_k$ it extends the old interval using exactly two new labels per new triangle; in $J_k$ it includes the specified unit plain tail, or for nominal three-edge tails either the minimum-leaf labeling at $a$ or both a free-leaf three-edge labeling at $a$ and a minimum-leaf five-edge labeling at $a-2$. All introduced edge differences are supported on primes at most thirteen.
\end{theorem}
\begin{proof}
Put $p=c-2$. First treat the case in which all near arms are at most $p$ and $p\ge5$. Designate the connector as the last (largest) target. For $k=3$, use the last-connector groups of Lemma~\ref{lem:connector-prefix-seeds}. If the first two targets are at most four, complete them and extend the connector consecutively from its maximum. If only the first is at most four, use the two-port group, whose remaining increments for the second arm and connector are positive, ordered and with the latter at least three. If both are at least five, use the three-port group with first representative in $\{5,6,7\}$. Grow the three tracks equally to the first target, retire it and apply the two-track exit. In these cases the connector reaches $p$ at the odd maximum. For $k=4$, use the four variable arms of the two-to-four or adjacent-root construction of Theorem~\ref{thm:arbitrary-two-four-opening}, putting the outward arm (the connector) last, including in an equality of largest lengths. The all-exact regime with all targets at most four does not occur. The consecutive or ordered retirement completion in that theorem puts the last terminal at the odd maximum. In $J_4$, the exceptional three-tail groups of that theorem use the free-leaf three-tail and minimum-leaf five-tail alternatives; carry out the same retirement and subsequent graft in either alternative. From the maximum apply the stem-two fork theorem (Theorem~\ref{thm:triangular-rooted-fork-extension}) for a degree-three second branch, or the three-arm graft (Corollary~\ref{cor:four-leaf-local-graft}) for degree four.

Consider $2\le p\le6$ otherwise. If there is a near target at most six, apply part 3 of Lemma~\ref{lem:mixed-interior-prefixes}. The continuing near increments are positive and nondecreasing because the original targets are nondecreasing and their prefixes are nonincreasing. For one active terminal use the stem-two graft or fork at the maximum. For two use the appropriate two-to-three or two-to-four opening (Theorems~\ref{thm:arbitrary-two-three-transition} and~\ref{thm:arbitrary-two-four-opening}). If three remain, necessarily $k=4$, with the canonical three-port state, so apply Theorem~\ref{thm:ordered-three-four-opening}. If instead all near targets are at least seven, choose the common profile of part 1 and determine the positive ordered continuing increments. At its known boundary the unrestricted five-arm opening (Theorem~\ref{thm:unrestricted-routed-five-opening}) selects a state for precisely these increments and the far lengths. Choose the prefix labeling with that selected state and concatenate the two constructions.

Suppose henceforth $p\ge7$ and not all near targets are at most $p$. Let $j$ be their number at most $p$. If $j=0$ and $k=4,p=7,8,9$, use part 2 with $p_0=p-3$. After the block of three triangles on each track the connector has length $p$ and each side prefix length is at most $p$, strictly below its target. The required residual lengths and final boundary are determined by the common profile. Select the final state from the unrestricted five-arm opening, and use the certified prefix and block that attain that state. For $j=0,k=3,p\ge7$ or $j=0,k=4,p\ge10$, use part 4 with $j=m=0$, $p_0=P_0$. The difference $p-p_0=3h$ is at least three or six, respectively. The near increments are positive and ordered and before common growth they are at least $3h+1$. Apply the routed part of the unrestricted five-arm theorem, adding stem length $3h+2$ at the first port and all near and far increments.

Finally suppose $1\le j\le k-2$. Use part 4. The increment of each preceding long side is a nonnegative multiple of three, and those increments followed by $p-p_0$ are nondecreasing: the representative inequalities give $r_i\le A_{m+i}-A_{m+i-1}+r_{i-1}$ for $i\ge2$, and $p_0\le p-A_j+r_l-\delta$ if a long side precedes the connector. The first long representative fits because $R_1\le A_{m+1}$. If none precedes, $P_0\le p$. Grow all active tracks by the first increment, retire that completed arm, and continue with the differences of successive increments, using the nested recurrence of Lemmas~\ref{lem:residue-three-track} and~\ref{lem:residue-four-track}. At connector length $p$ the later sides have prefix lengths $v_i+p-p_0\le p$ in nonincreasing order, so their residual lengths are positive and ordered. If two tracks remain, apply the appropriate two-port opening. If three remain, then $k=4,j=1$; the subtracted $\delta=3$ guarantees at least one additional three-track growth block after retiring a long side, and for a fixed short side $p-p_0\ge3$ since $p\ge7$. Hence the three-port state is canonical, and Theorem~\ref{thm:ordered-three-four-opening} finishes the remaining connector and arms.

Each step acts only on its designated terminal vertices, uses precisely the next labels for its new triangles and preserves all previously labeled edges and the plain tail. The cases exhaust $c\ge4$.
\end{proof}

\Needspace{5\baselineskip}
\begin{theorem}[Finite distance reduction at a mixed-degree connector-interior root]\label{thm:mixed-interior-distance-reduction}
Let $T$ have exactly one vertex of degree three, one of degree four, and every other vertex of degree at most two. Let $w$ be an original vertex strictly inside their connector, at distances $d\le e$ from the two branching vertices (in either degree order). For arbitrary positive exterior-arm lengths, if $(d,e)\notin\mathcal E$ then
\[
 H(T,w;t)\text{ is uniformly prime}\quad\Longleftrightarrow\quad t\text{ is odd},
 \qquad 4\le\tau(H(T,w;t))\le30030\quad(t\text{ odd}),
\]
where the finite set $\mathcal E$ is given by
\[
\begin{array}{c|l}
d& e\text{ with }(d,e)\in\mathcal E\\\hline
1&1,2,3\\
2&2,3,4,5,6\\
3&3,4,5,6,7,8\\
4&4,5,6,7,8,9,10\\
5&5,6,8,9\\
6&6,8 .
\end{array}
\]
In particular every such root with $d\ge7$, or with $e\ge11$, is classified with no restriction on the exterior arms. The set $\mathcal E$ consists of the remaining distance pairs for this construction; no assertion of nonuniform primality is made for them.
\end{theorem}
\begin{proof}
Even tails are excluded by the triangular-block independence obstruction. For odd $t$ take an even start by signed reflection. Work initially with the unit plain tail if $t=1$, or the minimum-leaf three-edge tail at the interval shifted by $t-3$ if $t\ge3$.

For $d=1,e\ge4$, use $J_k$ of Theorem~\ref{thm:mixed-reserved-connector}, with $k$ the degree of the nearer branch. In a three-tail substitution use the free-leaf version for $t=3$; for $t\ge5$ use the minimum-leaf five-tail version starting two labels earlier than the nominal three-tail start, and prepend $t-5$ labels. For $d\ge2$ take $p=d-2$. When $p\ge5$, choose $p_0\in\{5,6,7\}$ congruent to $p$ in the initial prefix table of Lemma~\ref{lem:single-branch-prefixes}, and grow both tracks by $p-p_0$ using equal two-track blocks. If the original second prefix length is $s_0$, then at the resulting two-port state its length is $q_0=s_0+p-p_0\le d-4$. Thus $e-q_0\ge4$, and the configuration $F_k$ with remaining first stem two and second stem $e-q_0$ is supplied by the preceding theorem.

For $2\le d\le6$ use the same initial prefix table directly when $e\ge s_0+4$, where $s_0$ depends on $t_0$ and the start modulo three. In the other cases, necessarily $e\le10$, test the following flexible root-prefix shapes. Either orient the first reserved stem toward the distance $d$ or toward the distance $e$. If the chosen first distance is $D$ and other distance $E$, choose lengths $(P,Q)$ with
\[
 P=D-2\ge0,qquad 0\le Q\le E-4,\qquad P+Q>0,
 \qquad a+2(P+Q)+t_0+1\equiv1\pmod3.
\]
Prescribe the first and second terminals at the corresponding last two odd labels $b-3,b-1$. The two terminals are distinct by $P+Q>0$. For each finite distance, tail and start-congruence class the flexible-root records in \texttt{mixed\_interior\_prefixes.jsonl.gz} have precisely these profiles and the indicated orientation. The checker reconstructs their root and plain-path edges, tests the full offset permutations, prescribed terminals and minimum plain-leaf condition, and computes the exact union of their gcd masks. It need not cover a class for which this particular reduction is impossible. Combining those masks with the table cases, the pairs for which at least one required even-start class is not supplied are precisely the displayed set $\mathcal E$, including the three cases with $d=1,e\le3$. When a flexible prefix is supplied, the remaining second stem has length $E-Q\ge4$, so $F_k$ works in the selected orientation regardless of the degree of the first branch.

Except for the explicitly stated paired tail substitutions, the constructions preserve the minimum plain leaf for the three-edge tail, permitting prepending the $t-3$ earlier consecutive labels. Their prime support has period $30030$ and reflection gives the template bound. The lower bound follows from Proposition~\ref{prop:triangular-branch-template-lower}.
\end{proof}

Thus the unrestricted arm-length problem at connector-interior roots has been reduced to twenty-seven pairs of distances. Resolving the remaining short-distance interactions requires additional local cores, rather than a bound on the exterior-arm lengths.

\subsection{Short double-stem cores and a sharper distance reduction}

We continue to use the configuration $F_k$ of the preceding subsection, with its two old terminals at $a-3,a-1$, where $a$ is even and $a\equiv1\pmod3$. The first stem has two triangles. For the second stem of length one, two or three it is possible to introduce both branching vertices in a single core and then retire its five exterior arms.

\begin{lemma}[Short staggered prefixes with connector prefix of length one]\label{lem:mixed-one-prefix}
In $F_k$ with $c=3$, put $p=1$. On the even-start class $a\equiv1\pmod3$, there are finite masks $U_k$ and $S_{k;A_1,\ldots,A_m}$ modulo $30030$ with the following properties. Here $A_1\le\cdots\le A_{k-1}$ are the first branch's exterior targets, and its first $m$ targets are all and only those at most six.
\begin{enumerate}
\item If $m=0$ and $a$ lies in $U_k$, take the connector prefix of length one and a common profile of the side lengths $6\ge v_1\ge\cdots\ge v_{k-1}\ge1$. At its next boundary $b\equiv1\pmod3$, this same profile supports each of the specified states of $B^{(k)}_{b\bmod210}$, with connector first.
\item If $m\ge1$ and $a$ lies in $S_{k;A_1,\ldots,A_m}$, complete the first $r$ sides, for some $1\le r\le m$, and take the connector prefix of length one. The other side-prefix lengths are nonincreasing, positive, at most six, and strictly below their targets. Among the remaining $k-r$ ports the connector is first, and the state is the odd maximum, the two-port state, or the canonical three-port state, respectively.
\end{enumerate}
In either case the labeling extends to all five prescribed exterior lengths and the full connector. All new differences are supported on primes at most thirteen.
\end{lemma}
\begin{proof}
The finite records in \texttt{short\_connector\_p1\_prefixes.jsonl.gz} use the geometry and output-state tests of Lemma~\ref{lem:mixed-interior-prefixes}, now with $p=1$. The independent checker tests the full new interval, the two fixed old offsets, all triangle edges and their support. There are two common-profile groups and $110$ groups with fixed short targets. In a common-profile group intersect the actual valid masks for every required state at a common boundary and a common length profile, then take the union over profiles. This is $U_k$. In a short-target group take the union of the masks over all allowed profiles and prescribed output states; this is $S_{k;A_1,\ldots,A_m}$. There are $4339$ and $3898$ even start residues in $U_3,U_4$, respectively, among the $5005$ residues of the required congruence class. No full coverage is asserted for these individual masks.

The completion is the same as the short-prefix step of Theorem~\ref{thm:mixed-reserved-connector}. All continuing side lengths are positive and ordered because the side targets are nondecreasing and the side prefixes nonincreasing. In part 1 use the selectable five-arm opening of Theorem~\ref{thm:unrestricted-routed-five-opening}, choosing its required state after the common profile has been fixed. In part 2 use the stem-two graft or fork from the maximum, the appropriate two-port opening, or the canonical three-to-four opening. In each case the last two connector triangles are supplied by that extension. The old labeling remains unchanged.
\end{proof}

\begin{lemma}[Direct short double-stem cores]\label{lem:short-double-stem}
In $F_k$, with $k=3$ or $4$, if $c\in\{1,2,3\}$ there is a complete extension for all five positive exterior lengths. It uses exactly two new labels per new triangle, all original vertices are odd-labeled, and every new edge difference is supported on primes at most thirteen.
\end{lemma}
\begin{proof}
Sort all five targets as $A_1\le\cdots\le A_5$, marking the indices of the $k-1$ arms at the first branch. Take the six regimes of Lemma~\ref{lem:direct-short-mixed}, with the same seed lengths and output requirements but the two stems of lengths $2,c$ beginning at the two distinct old ports. For clarity, write $n_p$ for the number of active ports after a seed. The six regimes are:
\begin{enumerate}
\item[$n_p=0$.] If $A_5\le4$, complete all five arms exactly.
\item[$n_p=1$.] If $A_4\le4<A_5$, complete the first four, and give the last arm prefix length at most five at the odd maximum.
\item[$n_p=2$.] If $A_3\le4<A_4$, complete the first three and take last two lengths $(u,v)$ with $1\le v\le\min(u,2)$ and $u\le5$ in the two-port state.
\item[$n_p=3$.] If $A_3\ge5$ and $A_2\le6$, complete the first two. With $R\in\{5,6,7\}$ congruent to $A_3$ modulo three, take last three lengths $(r,v,w)$ with $4\le r\le R$, $r\equiv R\pmod3$ and $1\le w\le v\le r$, $w\le r-3$.
\item[$n_p=4$.] If $A_1\le6<A_2$, complete the first. With $S\in\{7,8,9\}$ congruent to $A_2$ and $U\in\{4,5,6\}$ congruent to $A_3$ modulo three, take lengths $(s,u,v,w)$ satisfying
\[
\begin{aligned}
 1&\le s\le S, & s&\equiv S\pmod3,\\
 1&\le u\le s+((U-s)\bmod3), & u&\equiv U\pmod3,\\
 1&\le w\le v\le u, & w&\le u-3.
\end{aligned}
\]
\item[$n_p=5$.] If $A_1\ge7$, take $R\in\{7,8,9\}$ congruent to $A_1$ and $S,U\in\{4,5,6\}$ congruent to $A_2,A_3$. In addition to the latter inequalities for $u,v,w$, choose
\[
 1\le r\le R,\quad r\equiv R\pmod3,\qquad
 1\le s\le r+((S-r)\bmod3),\quad s\equiv S\pmod3 .
\]
\end{enumerate}
For $n_p\ge2$ the boundary after the seed is congruent to one modulo three and the last $n_p$ ports have the ordinary nested entry state. In the five-port case allow the enlarged entry relation of Lemma~\ref{lem:five-track-entry-extension} when $r\le R-3$. Equal fixed target lengths can be permuted together with their marks, so only the canonical order among such equal lengths is needed.

For $c=3$ we may first account for those starts supplied by Lemma~\ref{lem:mixed-one-prefix}. In any of the six finite groups there is a fixed list of the exact arm lengths and a lower bound on each of the variable targets. For regimes 1--3 each variable target is at least five, and for regimes 4--5 each is at least seven. Thus for a marked subset enumerate all tuples of the first branch's truncated lengths: a fixed target is exact, and an unfixed target has representative $5,6,7$ for regimes 1--3 or representative $7$ for regimes 4--5, where $7$ represents every target at least seven. Sorting the short representatives gives the actual short-target list of Lemma~\ref{lem:mixed-one-prefix}; when the list is empty use $U_k$. Intersect the masks of that lemma over all these tuples. This intersection supplies every start for every choice of actual targets in the finite group. It is harmless that this enumeration can include extra tuples because of the ordering or congruences of the targets.

The remaining starts are covered by \texttt{short\_connector\_cores.jsonl.gz}. The new-label count of each record is $n=2(2+c+\sum_i L_i)$, where $L_i$ are its seed lengths. The odd list starts with the two old offsets, then follows the first stem, second stem, and five arms in order. The even list follows their triangles. The checker tests the full new permutations, old labels, actual old and new positions and entry-state membership. The two incident edges of an arm's first triangle are evaluated at each of the two stem ends separately. The edge joining the two new vertices of that triangle and every other edge of the core are common. For a marked subset the actual gcd mask is the intersection of the common mask and the appropriate two origin-edge masks for each arm. In particular, a record can serve a different marked subset only when all its newly assigned edges pass the tests. There are $255$ profile groups for each $c$, or $3812$ marked groups per connector, and the mask union of these direct records together with the prefix intersections just described covers every required residue in every group.

The length arithmetic is the retirement argument of Lemma~\ref{lem:direct-short-mixed}. In regime 2 the remaining increments are nonnegative and ordered, with the last at least three. In regime 3 the first active increment is divisible by three, and growth to its completion leaves that same two-port exit. For regimes 4 and 5, the representative inequalities give ordered nonnegative increments, the first two or three divisible by three, and the last at least three greater than the second or third, respectively. This follows, for example, from $s\le A_2-A_1+r$ and $u\le A_3-A_2+s$ when the corresponding arms are active. With an enlarged five-track entry the first increment is at least three; first grow all five tracks by three using Lemma~\ref{lem:five-track-entry-extension}. Then use ordinary retirement (Theorem~\ref{thm:five-track-retirement}). Regimes 0 and 1 use the exact seed or consecutive extension from its maximum. The prescribed origins and lengths are retained in every case, and every new interval and difference meets the required conditions. The residue masks have period $30030$, including the state tests of period $210$.
\end{proof}

\begin{corollary}[Unrestricted two-port mixed-branch completion]\label{cor:unrestricted-mixed-two-port}
For $F_k$, $k=3,4$, every positive remaining connector length $c$ and all positive exterior-arm lengths admit the required local completion at every even $a\equiv1\pmod3$, with prime support at most thirteen.
\end{corollary}
\begin{proof}
Use Lemma~\ref{lem:short-double-stem} for $c=1,2,3$ and Theorem~\ref{thm:mixed-reserved-connector} for $c\ge4$.
\end{proof}

The restriction on the boundary class in this local assertion is substantive. If $a\equiv15018\pmod{30030}$, the old lower port $a-3$ is divisible by $3,5,7,11,13$. Any edge from it to a new even label has an odd difference of absolute value at least three. If that difference is supported on the primes at most thirteen, an odd prime factor of the difference also divides $a-3$. Thus that port cannot be used as the origin of a new triangle by such a bounded-support extension with these fixed offsets. This is an obstruction to the prescribed local state and support, not to uniform primality of the underlying graph.

\begin{theorem}[Reduction to seven connector-interior distance pairs]\label{thm:mixed-seven-distance-reduction}
In the setting of Theorem~\ref{thm:mixed-interior-distance-reduction}, the equivalence
\[
 H(T,w;t)\text{ is uniformly prime}\quad\Longleftrightarrow\quad t\text{ is odd}
\]
holds with $4\le\tau(H(T,w;t))\le30030$ in the positive cases, for arbitrary exterior-arm lengths and every pair of distances $d\le e$ except possibly
\[
 \mathcal E'=\{(1,1),(1,2),(1,3),(2,2),(2,3),(3,3),(3,5)\}.
\]
In particular all connector-interior roots at distance at least four from both branches are classified, as are all those with $d\ge2,e\ge6$.
\end{theorem}
\begin{proof}
The preceding distance reduction supplies all pairs outside its set $\mathcal E$. For the pairs in $\mathcal E$ with $d\ge2$, initially use the prefix table of Lemma~\ref{lem:single-branch-prefixes} at the even unit- or nominal three-tail start. Its two prefix lengths are $p=d-2$ and $q_0$. Whenever $q_0<e$, the other remaining stem has positive length $e-q_0$, and Corollary~\ref{cor:unrestricted-mixed-two-port} completes the graph without the former restriction $e-q_0\ge4$.

For the other starts allow either orientation $(D,E)=(d,e)$ or $(e,d)$, with $D\ge2$, and the flexible prefixes
\[
 p=D-2,\qquad 0\le q<E,\qquad p+q>0 .
\]
At the next boundary $b=a+2(p+q)+|t_0|+1\equiv1\pmod3$ prescribe the two terminals at $b-3,b-1$, in that order. The remaining second stem has length $E-q\ge1$. With $t_0=1$ a unit tail is sufficient; with $t_0=3$ require its minimum leaf at the nominal start. Also allow a free-leaf three-tail at the nominal start, and a minimum-leaf five-tail starting two labels earlier. Finally, a unit-tail seed with its minimum leaf may be extended to any odd tail by prepending consecutive labels. At the nominal three-tail start this last option uses a unit-tail prefix beginning two labels later.

The independent checker reconstructs the root-prefix records of \texttt{short\_connector\_}\allowbreak\texttt{prefixes.jsonl.gz}, together with the previous flexible prefixes. It verifies the exact length profiles and orientation, distinct prescribed terminals, label permutations, plain-path edges, minimum-leaf conditions when required, actual new boundary and every edge gcd and support mask. A root-prefix mask is used only when its terminal boundary admits the corresponding local completion. For each distance pair keep three masks: the unit-tail mask, the actual three-tail mask, and the mask for any odd tail of length at least five at its nominal three-tail start. A minimum-leaf three-tail supplies both of the latter masks. A free-leaf three-tail supplies only the second; a minimum-leaf five-tail supplies the third with the translated start. A minimum-leaf unit-tail contributes to both of the latter masks after translation by two. The union with the prefix-table cases covers all three required masks for precisely the pairs of $\mathcal E\setminus\mathcal E'$ in the certificate. These finite checks impose no restriction on the exterior lengths, since every local completion has unrestricted lengths.

The independence obstruction excludes all even tails. The verified minimum-leaf constructions permit the indicated prepending of any additional even number of consecutive labels, and signed reflection deals with odd starts. The edge and state conditions have period $30030$. Proposition~\ref{prop:triangular-branch-template-lower} gives the lower bound, completing the proof.
\end{proof}

The remaining seven distance pairs require separate short initial cores; none is asserted to be a counterexample to uniform primality.

\subsection{Completion of all mixed-degree connector-interior roots}

We retain the two branching degrees three and four, and the distance order $d\le e$ for an original root strictly inside their connector. The seven pairs in Theorem~\ref{thm:mixed-seven-distance-reduction} require a jointly labeled initial core, rather than the prescribed two-port prefix. There is also a weaker leaf condition that permits a unit-tail labeling to be used for all longer odd tails.

\begin{lemma}[Two-label extension at a unit plain tail]\label{lem:extendable-unit-tail}
Suppose a coprime labeling of an integer interval beginning at an even integer $b$ has a unit plain tail whose leaf has label $b+\ell$, where $\ell$ is even and nonnegative. If
\[
 \gcd(b-1,\ell+1)=1,
\]
then the plain tail can be extended to any odd length $t\ge3$ by adding precisely the labels
\[
 b-1,b-2,\ldots,b-(t-1)
\]
in this order outward from that leaf. If the old edge differences and $\ell+1$ are supported on primes at most thirteen, the extended labeling has the same support bound.
\end{lemma}
\begin{proof}
The first new edge joins $b+\ell$ to $b-1$, with difference $\ell+1$, so the stated gcd condition is exactly its coprimality condition. Every subsequent edge joins consecutive labels. The new leaf has the minimum label of the extended interval, and all old labels remain distinct and unchanged. The additional labels together with the old interval form one consecutive interval, beginning at $b-(t-1)$.
\end{proof}

\begin{theorem}[Complete mixed-degree connector-interior classification]\label{thm:complete-mixed-connector-interior}
Let $T$ be a tree with one vertex of degree three, one vertex of degree four, and all other vertices of degree at most two. Let $w$ be an original vertex strictly inside the path joining its two branching vertices. Attach a plain path of positive length $t$ to $w$ in the triangular expansion of $T$. Then, for every choice of the five positive exterior-arm lengths and of the two positive connector distances,
\[
 H(T,w;t)\text{ is uniformly prime}
 \quad\Longleftrightarrow\quad t\text{ is odd}.
\]
In the positive cases $4\le\tau(H(T,w;t))\le30030$.
\end{theorem}
\begin{proof}
Theorem~\ref{thm:mixed-seven-distance-reduction} handles all but the pairs
\[
 (d,e)\in\{(1,1),(1,2),(1,3),(2,2),(2,3),(3,3),(3,5)\}.
\]
Even tails are excluded by the triangular-block independence obstruction. We work with even interval starts; signed reflection supplies the odd starts.

For the remaining pairs use a direct initial core consisting of the new root, the two stems of lengths $d,e$, the plain tail, and five exterior-arm prefixes. Sort the five prescribed exterior lengths nondecreasingly, and mark the indices of the arms at the stem of length $d$. When $d=e$, the two stems can be exchanged, so choose the degree-three branch at that stem and mark exactly two arms; otherwise both marked sizes two and three are required. Among equal fixed targets use the canonical mark order of Lemma~\ref{lem:short-double-stem}. This relabels only arms whose prescribed lengths are equal.

Use exactly the six finite length regimes of Lemma~\ref{lem:short-double-stem}, with $n_p$ active ports and the same representative inequalities, seed profiles $L=(L_1,\ldots,L_5)$, and output-state constraints. The two stems and the new root replace the two old ports in that lemma. For an actual seed tail length $|t_0|$, its order is
\[
 n=2(d+e+\textstyle\sum_i L_i)+|t_0|+1.
\]
The finite seed records in \texttt{seven\_root\_cores.jsonl.gz} contain the odd offsets in root-first order, then the two stems, the five arms, and the remaining odd vertices of the tail. The even offsets follow the stem and arm triangles and the alternating plain tail. Each record has one of the four tail types: a unit tail, a three-tail with minimum leaf, a free-leaf three-tail, or a five-tail with minimum leaf.

For each profile and mark, all newly introduced edge differences are tested, with the two possible pairs of incident origin edges at the first triangle of every arm checked separately. The common mask includes the stem, plain tail, the edge between the two new vertices of each first arm triangle, and all other arm edges. A marked subset uses the appropriate origin mask for each arm, so a reassignment of a record to another subset is permitted only after testing the actual edges of that reassigned graph. The checker \texttt{verify\_seven\_root\_cores\_v128.py} independently reconstructs the full new-label permutations, the rooted graph, the terminal positions, their applicable nested entry relation or enlarged five-track entry relation, the minimum leaf where required, and every edge gcd and support condition. The ordered retirement of Lemma~\ref{lem:short-double-stem} then supplies the full five arbitrary exterior lengths from each seed. In particular an enlarged five-track entry is used only when the first increment is at least three. Thus no boundedness assumption on the actual lengths is made.

It remains to verify coverage at the initial tail. Let $C_1(d,e),C_3(d,e),C_{\ge5}(d,e)$ be the masks furnished by the preceding flexible-prefix construction, where for any $t\ge3$ the nominal three-tail start is $a_0+t-3$ on an interval beginning at $a_0$. Reconstruct them by the checker of Theorem~\ref{thm:mixed-seven-distance-reduction}. The cardinalities of their complements among even residues modulo $30030$ are
\[
\begin{array}{c|r|r|r}
(d,e)&t=1&t=3&t\ge5\\\hline
(1,1)&15015&15015&15015\\
(1,2)&15015&15015&15015\\
(1,3)&15015&15015&15015\\
(2,2)&10010&10010&10010\\
(2,3)&5005&5005&5005\\
(3,3)&10010&1144&5005\\
(3,5)&5005&143&0
\end{array}
\]
These are start-residue requirements, not counts of graphs. They are independent of the exterior lengths or their marks.

For a unit-tail record use its entire valid mask in $C_1$. In addition, compute the mask of the edge between offset $-1$ and the actual even plain leaf $\ell$; retain only differences supported on primes at most thirteen. By Lemma~\ref{lem:extendable-unit-tail}, the intersection of this optional edge mask with the unit-tail mask supplies both longer-tail masks at nominal starts two labels earlier. Indeed, for tail length $t$ use that unit-tail seed at $a_0+t-1$ and add the $t-1$ earlier labels. The optional edge is not required for using the unit-tail record itself. A minimum-leaf three-tail supplies both longer-tail masks at the nominal start. A free-leaf three-tail supplies only the actual three-tail mask. A minimum-leaf five-tail supplies the longer-tail mask at nominal starts two labels later than its actual start, with further consecutive prepending when $t>5$.

For each of the seven distance pairs there are $255$ unmarked profile groups. There are $1906$ marked groups for each equal-distance pair and $3812$ for each unequal-distance pair, hence $20966$ marked groups in all. The independent checks accumulate the mask unions just described, together with the preceding masks, for every marked profile in every group. All three masks are full in every case. In particular the finite requirements comprise $594176440$ marked profile-residue-tail-regime cases not already supplied by the previous reduction, with none left uncovered. The residue tests are exact: all used differences are supported on primes dividing $30030$, and every applied recurrent relation has period $210$ dividing $30030$. The finite seed plus the subsequent retirement therefore gives the required coprime labeling for every even start and every positive set of exterior lengths. The tail step gives every odd $t$ and the support period gives the template upper bound. Proposition~\ref{prop:triangular-branch-template-lower} gives the lower bound.
\end{proof}

\begin{corollary}[Mixed-degree classification on the closed branching connector]\label{cor:mixed-closed-connector}
For a tree $T$ with the two branching degrees three and four, let $w$ be any original vertex on the closed path between the branching vertices, including either branching endpoint. Then $H(T,w;t)$ is uniformly prime precisely when the positive plain-tail length $t$ is odd, with $4\le\tau(H(T,w;t))\le30030$ when it is uniformly prime. All five exterior lengths and the full connector length are unrestricted.
\end{corollary}
\begin{proof}
Theorem~\ref{thm:complete-mixed-connector-interior} deals with interior original vertices on the connector. The two endpoint cases are Theorem~\ref{thm:all-mixed-branch-roots}.
\end{proof}

The exterior-interior root placements are covered by Theorem~\ref{thm:mixed-degree-all-roots-complete}.

\subsection{Exterior roots with a long mixed-degree connector}

We next allow the plain-tail root to lie on an exterior arm, including its terminal vertex. In contrast to the initial forms $F_k,J_k$ of the connector-interior construction, the connector now starts at the end of the inward stem; a continuing outward arm starts at the plain-tail root or at a distinct old terminal. In the following local configurations, $z$ is the first branch, of degree $k\in\{3,4\}$, the connector of length $c$ leads from $z$ to the second branch $z'$, and the remaining arms number $k-2$ at $z$ and $6-k$ at $z'$.
\begin{enumerate}
\item[$O$.] At an even boundary $a\equiv1\pmod3$ the specified old terminals are $a-3,a-1$. Attach a stem of two triangles at the lower terminal and an arbitrary positive outward arm at the other terminal.
\item[$J$.] At a new root with a positive plain tail, attach a stem of one triangle and an arbitrary positive outward arm.
\item[$G$.] At a specified odd maximum $a-1$ of an already used interval, attach a stem of two triangles.
\item[$L$.] At a new root with a positive plain tail, attach a stem of one triangle; there is no outward arm.
\item[$K$.] At a specified odd maximum $a-1$, with $a\equiv0\pmod3$ even, attach a stem of one triangle.
\item[$Z_q$.] At a new root with a positive plain tail and an outward arm of fixed length $q\in\{1,2\}$, attach a stem of two triangles.
\end{enumerate}
In $O,J$ the variable nonconnector lengths include the outward length. Put $n=k$ in these forms and $n=k-1$ in the others, so that there are $n$ variable lengths before the second branch is reached, including the connector prefix. In new-root forms the interval starts at an even label $a$. In old-interval forms only the specified old terminals are shared with the rest of the labeled graph.

\begin{lemma}[Ordered exterior prefixes with arbitrary marked outward arms]\label{lem:long-exterior-prefixes}
Put $p=c-2$. Assume $p\ge7$ in part (i), with $p\ge10$ if $n=4,j=0$, and assume $p\ge5$ in part (ii). Sort the $n-1$ nonconnector targets $A_1\le\cdots\le A_{n-1}$ and let $j$ be the number at most $p$. Insert the connector into position $j+1$, and preserve the outward-arm index when present. The following finite seed profiles exist in each local form, independently of the indicated actual target lengths. In each case the active terminals are the last $n_p$ positions, in the stated order; at the next even boundary $b$ the last one is $b-1$, the last two if present are $b-3,b-1$ with $b\equiv1\pmod3$, and for three or four active ports the earlier offsets belong to the ordinary recurrent entry relation of Lemma~\ref{lem:residue-three-track} or Lemma~\ref{lem:residue-four-track}.

\emph{(i) Connector not last.} Suppose $j<n-1$. Let $m$ be the number of the first $j$ targets at most six and put $l=j-m$. Complete the first $m$ exactly. When $l>0$, take $R_1\in\{7,8,9\}$ congruent to $A_{m+1}$ modulo three, and $R_i\in\{4,5,6\}$ congruent to $A_{m+i}$ for $2\le i\le l$. Take $P_0\in\{4,5,6\}$ congruent to $p$. The lengths of the corresponding seed arms and connector prefix are $r_1,\ldots,r_l,x$, satisfying
\[
\begin{split}
1\le r_1&\le R_1,\quad r_1\equiv R_1\pmod3,\\
1\le r_i&\le r_{i-1}+((R_i-r_{i-1})\bmod3),\quad r_i\equiv R_i\pmod3,\\
x&\equiv P_0\pmod3,\qquad 1\le x\le
\begin{cases}
 P_0,&j=0,\\
 P_0+3,&j>0,\ l=0,\\
 r_l+((P_0-r_l)\bmod3)-\delta,&l>0,
\end{cases}
\end{split}
\]
where $\delta=3$ if $n=4,j=1$ and $0$ otherwise, and all residues in parentheses lie in $\{0,1,2\}$. In the subcase $n=4,j=m=1$ with $p\in\{7,8,9\}$, replace the upper bound $P_0+3$ by $P_0$. For the remaining $n-j-1$ longer targets take nonincreasing positive prefix lengths at most $x$. There are $n_p=n-m$ active ports.

\emph{(ii) Connector last.} Suppose $j=n-1$. Write the targets in their order as $T_1\le\cdots\le T_n=p$ and use the following regimes.
\begin{enumerate}
\item If $T_{n-1}\le4$, complete the other arms exactly, with connector prefix at most five and $n_p=1$.
\item If $T_{n-1}\ge5$ and either $n=2$ or $T_{n-2}\le4$, complete the first $n-2$ arms, with last two prefixes $(u,v)$ satisfying $1\le v\le\min(u,2)$, $u\le5$, and $n_p=2$.
\item If $n\ge3$, $T_{n-2}\ge5$, and either $n=3$ or $T_1\le6$, complete the first $n-3$ arms. Let $R\in\{5,6,7\}$ be congruent to $T_{n-2}$. Take last three prefixes $(r,u,v)$ with $1\le r\le R$, $r\equiv R\pmod3$, $1\le v\le u\le r$, $v\le r-3$, and $n_p=3$.
\item Otherwise $n=4,T_1\ge7$. Let $R\in\{7,8,9\}$, $S\in\{4,5,6\}$ be congruent to $T_1,T_2$ respectively. Take prefixes $(r,s,u,v)$ with
\[
\begin{aligned}
1\le r&\le R, & r&\equiv R\pmod3,\\
1\le s&\le r+((S-r)\bmod3), & s&\equiv S\pmod3,\\
1\le v&\le u\le s, & v&\le s-3,
\end{aligned}
\]
and $n_p=4$.
\end{enumerate}
The seed uses the full interval of new labels, all original vertices odd, with edge differences supported on the primes at most thirteen. In new-root forms the seed is one of the unit-tail, minimum-leaf three-tail, free-leaf three-tail or minimum-leaf five-tail forms of Theorem~\ref{thm:complete-mixed-connector-interior}, with complete coverage for any positive odd plain tail.
\end{lemma}
\begin{proof}
The finite groups are specified by the local form, $k$, and the listed fixed lengths and residue representatives. In part (ii), the group generator does not use the numerical connector prefix $p$: the first two regimes use the fixed completed sides, the third uses the fixed sides and $R$, and the fourth uses $R,S$. Thus for $p=5,6$ the groups are among the very same certified groups; regimes 1 and 2 have prefixes at most five, regime 3 has $R\le p$ (since $T_{n-2}\le p$), and regime 4 is impossible. In (i) additionally specify $j,m$, and in (ii) specify $n_p$. There are $831$ groups. For each group in $O,J$ the outward index is any position other than the connector; among equal fixed completed targets we may choose the first such index by relabeling equal arms. There are $1757$ groups counting the marked outward indices, including the single unmarked case for each of the other forms.

The certificate \texttt{long\_exterior\_prefixes.jsonl.gz} gives the odd offsets in the order of the old terminals or new root, stem, fixed outward arm if present, and the listed variable arms, followed by the odd vertices of any plain tail. The even offsets follow the corresponding triangle order and then the even vertices of that tail. If $d$ is the stem length, $q$ the fixed outward length (zero except in $Z_q$), $\ell_i$ the $n$ seed lengths and $t_0$ the seed tail, the interval length is
\[
 N=2(d+q+\textstyle\sum_i\ell_i)+\begin{cases}0,&t_0=0,\\ |t_0|+1,&t_0\ne0.\end{cases}
\]
The checker \texttt{verify\_long\_exterior.py} derives all groups from the displayed bounds independently of the certificate. It checks the full offset permutations, the specified old labels, the output positions and the ordinary entry relation at $a+N$. In $O,J$ it checks the two first-triangle origin edges for each arm both at the stem end and at the outward origin separately. The mask for a marked arm index uses precisely the outward pair there and the stem-end pair at every other index. All other edges, including the plain tail, are common. Every admissible mask is obtained by intersecting the supported-difference gcd masks and the actual state mask; thus no reassigned origin is assumed to be coprime without a check.

For the old-interval forms the union of masks in every marked group is the full required start class (one modulo three in $O$, zero in $K$, all even starts in $G$). For new-root forms the unit mask, actual three-tail mask, and nominal longer-tail mask are computed separately, using the even shifts and optional extension edge of Lemma~\ref{lem:extendable-unit-tail} exactly as in Theorem~\ref{thm:complete-mixed-connector-interior}. These three unions are all the full even residue set modulo $30030$. The exact verification has $275659$ seed rows and $45620575$ required residue-tail cases, with no uncovered case. The restricted bound $x\le P_0$ in the indicated smaller-$p$ subcase is checked separately, giving $2702700$ required residue-tail cases with no uncovered case. State membership is periodic modulo $210$, dividing $30030$; the edge prime support divides the same full period. The certification therefore proves these seed statements at every integer start in the specified classes. Only the seed lengths, not the eventual targets, are bounded.
\end{proof}

\begin{lemma}[Common-profile entry for the three shorter connector lengths]\label{lem:selectable-exterior-prefixes}
In $O,J$ with $k=n=4$, suppose $p\in\{7,8,9\}$ and the three nonconnector targets exceed $p$. For each allowed start and marked outward index there is a fixed profile
\[
 (p_0,v_1,v_2,v_3),\qquad p_0\in\{p,p-3\},\qquad
 p_0\ge v_1\ge v_2\ge v_3\ge1,
\]
with the connector first. If its next boundary is $b$, then for $p_0=p$ this same profile can end at any prescribed state of $B^{(4)}_{b\bmod210}$ of Lemma~\ref{lem:three-four-routing}. For $p_0=p-3$, this same profile can be followed by an equal block of three triangles on each track reaching any prescribed state of $B^{(4)}_{(b+24)\bmod210}$. In this latter case the prefix state may depend on the prescribed final state, but not the length profile. These statements have the same plain-tail and support guarantees as Lemma~\ref{lem:long-exterior-prefixes}.
\end{lemma}
\begin{proof}
The file \texttt{select\_exterior\_prefixes.jsonl.gz} contains the seed layouts for the three values of $p$, both local forms and each of the three possible outward indices, with the offset order of the preceding lemma. For each record the checker \texttt{verify\_select\_exterior.py} checks the actual origin edges for the marked index, every other edge, offset permutations, and admissible lengths. It computes the supported-difference mask for the exact four terminal offsets and their membership in the selectable family at the corresponding boundary.

For a fixed profile and a fixed even start residue $a$ modulo $210$, write $Q(s)$ for the union of masks ending in state $s$ at the next boundary $b$. When $p_0=p$ the required mask for this profile is
\[
 \bigcap_{s\in B^{(4)}_{b\bmod210}} Q(s).
\]
When $p_0=p-3$, let $D_b(s)$ be the certified predecessors of $s$ in the selectable family at $b$, using part 2 of Lemma~\ref{lem:mixed-interior-prefixes}. The required mask is instead
\[
 \bigcap_{s\in B^{(4)}_{(b+24)\bmod210}}
 \bigcup_{u\in D_b(s)} Q(u).
\]
Only after these intersections over every required state do we take the union over profiles. This order of operations is essential: it ensures that the subsequent side lengths and boundary are known before the final state is selected. The used predecessor blocks have been independently verified in Lemma~\ref{lem:mixed-interior-prefixes}. The mask computation applies separately to the permitted tail types, including the optional extension mask on the unit-tail edges before intersecting over states and shifting to the longer-tail starts. Thus the full union for each of the eighteen marked groups covers its required start classes for every tail regime. The independent check uses $585356$ rows and covers all $450450$ required residue-tail cases, with none uncovered. All masks use the exact period $30030$, proving the result.
\end{proof}

\begin{theorem}[Unrestricted exterior grafts for long connectors]\label{thm:long-exterior-graft}
In every local form $O,J,G,L,K,Z_q$ above, with $c\ge9$, all the indicated positive variable arm lengths and all far-arm lengths can be completed. The same conclusion holds for $c=7,8$ when every nonconnector target before the second branch is at most $c-2$. In the new-root forms the plain tail may have any positive odd length. Old labels are preserved, and exactly two new labels are used for each new triangle (with the specified additional root and plain-path labels in new-root forms). Every introduced edge difference is supported on primes at most thirteen.
\end{theorem}
\begin{proof}
First suppose the connector is last. In part (ii) of Lemma~\ref{lem:long-exterior-prefixes} the first regime extends the last terminal consecutively. In the second the last two residuals are ordered nonnegative and the last at least three, since $p\ge5$ and $v\le\min(u,2)$, so the two-track exit applies. In particular this last-connector argument also applies for $p=5,6$: regime 1 has prefix at most $p$; regime 2 has $u\le5\le T_{n-1}$ and $v\le2$; and in regime 3 the residuals are ordered since $v\le u\le r\le T_{n-2}$, with the last residual exceeding the first by at least three. Regime 4 cannot occur for these two values. In the third, $r\le T_{n-2}$ and $T_{n-2}-r$ is a multiple of three. Grow three tracks equally by this difference and retire the completed arm. The other residuals are nonnegative and ordered, the last at least three by $v\le r-3$. In the fourth, $r\le T_1$ and $s\le T_2-T_1+r$ because the latter integer is at least $r$ and has residue $S$. Hence the four residuals are ordered nonnegative with the first two divisible by three, and the last exceeds the second by at least three. Apply Theorem~\ref{thm:four-track-retirement}. In each case the last terminal, belonging to the connector, reaches length $p$ at the odd maximum. From it the stem-two fork of Theorem~\ref{thm:triangular-rooted-fork-extension} if $k=4$, or the three-arm graft of Corollary~\ref{cor:four-leaf-local-graft} if $k=3$, supplies the reserved two connector triangles and all far arms.

If $n=4,j=0$ and $7\le p\le9$, use Lemma~\ref{lem:selectable-exterior-prefixes}. The common profile fixes both the boundary and all side increments at connector length $p$ (including the optional equal block). Each remaining side target exceeds $p$, while its prefix is at most $p$, and the three positive increments are ordered. The selectable part of Theorem~\ref{thm:unrestricted-routed-five-opening} chooses a suitable final state and completes the reserved two connector triangles, side increments and far arms. Select the prefix, and its one-block predecessor if needed, to realize exactly that state. This handles the shorter all-active case.

Next suppose $j<n-1$ in the other cases, using part (i). The long completed-side increments $A_{m+i}-r_i$ are nonnegative, ordered, and multiples of three. In fact $r_1\le R_1\le A_{m+1}$, and the least integer at least $r_{i-1}$ with residue $R_i$ is at most $A_{m+i}-A_{m+i-1}+r_{i-1}$. If $l>0$ the same argument gives
\[
 p-x\ge A_j-r_l+\delta.
\]
If $l=0$, then $x\le P_0+3\le p$ (and $x\le P_0$ when $j=0$). Thus the connector increment follows the ordered multiples of three. Starting with the last $n-m$ terminals, successively apply equal recurrent blocks until each of the long shorter-side targets is exact, then retire its terminal. The nesting of the recurrent relations guarantees the next state. The subsequent equal growth of the remaining $n-j$ tracks brings the connector to length $p$. Every longer side has prefix at most $x$ initially, so has length at most $p$ at this point. Its residual is positive, and the residuals are nondecreasing because the initial longer-side prefixes are nonincreasing.

If two terminals remain, the connector is at the lower port. Apply Theorem~\ref{thm:arbitrary-two-three-transition} for $k=4$, or Theorem~\ref{thm:arbitrary-two-four-opening} for $k=3$. If three remain and $k=4$, they are in the canonical three-track state: in $n=4,j=1$ the final common growth is at least three by the subtracted $\delta$ when $l>0$, or by $p\ge10,x\le P_0+3$ when $l=0,p\ge10$, and by the restricted $x\le P_0$ when $l=0,p\in\{7,8,9\}$; in $n=3,j=0$ it is at least three since $p\ge7,x\le P_0$. A three-track growth block has canonical output by Lemma~\ref{lem:residue-three-track}. Use the ordered three-to-four opening of Theorem~\ref{thm:ordered-three-four-opening}.

The remaining possibilities are $O,J$ with $j=0$ and $n=k$, where three or four active paths must eventually become five. Put $H=p-x$. We have $H\ge3$ for $n=3$ or $H\ge6$ for $n=4$, and $H$ is a multiple of three. Each side increment is at least $H+1$; their order is nondecreasing. The routed form of Theorem~\ref{thm:unrestricted-routed-five-opening} extends the connector by exactly $H+2$ triangles starting from the first port, introduces the second branch, and completes all remaining side and far lengths. In this case the route replaces the final common growth and the two-triangle opening together. The seed and every extension have the prescribed origins of all arms. No already used label is changed. Any earlier labels reserved by the tail regime are appended outward from its certified leaf as in Lemma~\ref{lem:extendable-unit-tail}; this operation does not change the triangular core. The result has the stated prime support.
\end{proof}

\begin{theorem}[Mixed-degree exterior roots for every long connector]\label{thm:mixed-exterior-long}
Let $T$ have exactly one degree-three and one degree-four vertex, with connector length $c$. Suppose $w$ belongs to an exterior arm, possibly its leaf, and let $k$ be the degree of the nearest branch, $D$ its distance from $w$ and $Q$ the distance from $w$ to the exterior leaf. Thus $D\ge1,Q\ge0$. If $c\ge9$, then without restriction on $D,Q$ or any exterior-arm length,
\[
 H(T,w;t)\text{ is uniformly prime}\quad\Longleftrightarrow\quad t\text{ is odd},
 \qquad 4\le\tau(H(T,w;t))\le30030\quad(t\text{ odd}).
\]
\end{theorem}
\begin{proof}
Necessity is the triangular-block independence obstruction. For odd $t$ take an even full-interval start by signed reflection. For $D=1$ use $J$ when $Q>0$ and $L$ when $Q=0$. If $Q=0,D\ge2$, label the plain path consecutively from its leaf to $w$, whose label is the odd maximum, and append $D-2$ consecutive triangles; use $G$. If $Q>0$ and $D\ge Q+2$, use $C(Q,D-2;t)$ of Theorem~\ref{thm:all-triangular-chain-tail}, with the longer-arm terminal in the branch direction at the odd maximum, then use $G$. For $(D,Q)=(2,1),(2,2)$ use $Z_Q$ directly. For the nine pairs
\[
 (3,2),(3,3),(3,4),(4,3),(4,4),(4,5),(4,6),(5,4),(5,5)
\]
 the one-port prefix of Lemma~\ref{lem:single-branch-prefixes} labels $C(Q,D-2;t_0)$ with its second terminal at the odd maximum, so $G$ applies. Here and below $t_0=1$ for $t=1$, otherwise $t_0=3$ on the interval shifted by $t-3$; in the prefix cases with $t_0=3$ prepend the earlier $t-3$ labels at the minimum plain leaf.

In the residual domain $D\ge2,Q\ge D-1$, put $P=D-2$. For $P\ge5$, use the prefix table of Lemma~\ref{lem:single-branch-prefixes} with $P_0\in\{5,6,7\}$ congruent to $P$ and grow both tracks by $P-P_0$. The resulting outward length $q_0=s_0+P-P_0\le P-2<Q$. For $P\le4$ use the table directly if $q_0=s_0\le Q$. If $q_0<Q$, the prefix ports at $b-3,b-1$, $b\equiv1\pmod3$, lead to $O$ with two stem triangles and outward increment $Q-q_0$. If $q_0=Q$, attach the triangle on labels $b-3,b,b+1$ at the lower port. Its differences three, four and one are coprime at the indicated congruence, and the new boundary is $b+2\equiv0\pmod3$ with the new terminal at the odd maximum. Use $K$. Checking the table when $q_0>Q$ leaves only the eleven pairs already handled. All applications of $O,J$ have $n=k$, and the other forms have $n=k-1$. Theorem~\ref{thm:long-exterior-graft} supplies every such local form for $c\ge9$. All residual lengths are as prescribed in the actual rooted graph.

The prime support bound gives the period $30030$ and hence the upper template bound as before. Proposition~\ref{prop:triangular-branch-template-lower} gives the lower bound. The argument preserves the old labels even in the consecutive prefix cases; signed reflection deals with every odd starting label.
\end{proof}

\begin{corollary}[Complete mixed-degree all-root classification for long connectors]\label{cor:all-mixed-long-connector}
For the mixed-degree tree with $c\ge9$, at every original root $w$ and all positive $t$,
\[
 H(T,w;t)\text{ is uniformly prime}\quad\Longleftrightarrow\quad t\text{ is odd}
 \quad\Longleftrightarrow\quad
 \alpha(H(T,w;t))\ge\left\lceil |V(H(T,w;t))|/2\right\rceil.
\]
In positive cases $4\le\tau\le30030$. All exterior-arm lengths and every root position are unrestricted.
\end{corollary}
\begin{proof}
The closed-connector root cases are Corollary~\ref{cor:mixed-closed-connector}. Every other original vertex lies on an exterior arm, so Theorem~\ref{thm:mixed-exterior-long} applies. For odd $t$ all triangle third vertices together with alternating plain-path vertices give an independent half of the graph; the even-tail obstruction proves the other implication.
\end{proof}

The following completion treats exterior roots with connector length $1\le c\le8$, without bounding the exterior lengths, inward stem or outward distance.

\subsection{Completion of the short exterior connectors}

The local forms $O,J,G,L,K,Z_q$ used in Theorem~\ref{thm:long-exterior-graft} also permit a finite reduction when $1\le c\le8$. The finite parameters will be the connector length, the capped short-side targets and the ordinary retirement representatives. The actual exterior lengths will not be bounded.

For the first branch of degree $k=3$ or $4$, let $n=k$ in $O,J$ and $n=k-1$ in the other forms, as before. Before the connector is reached there are $n-1$ variable nonconnector targets, including the outward arm if it is variable. Sort them as $A_1\le\cdots\le A_{n-1}$, marking the outward index in $O,J$. For $c\ge2$, reserve the last two connector triangles and put $p=c-2\in\{0,\ldots,6\}$. Write $m$ for the number of these targets at most six.

\begin{lemma}[Partial masks for the short exterior prefixes]\label{lem:short-exterior-prefix-masks}
In any of the seven local forms and for each of the finite parameters
\[
 p\in\{0,\ldots,6\},\qquad
 1\le A_1\le\cdots\le A_m\le6,
\]
there are certified start masks for the following construction. The remaining targets are arbitrary lengths at least seven, in their given order. Omit the groups with $p\ge5,m=n-1,A_{n-1}\le p$, which are covered by the last-connector completion of Lemma~\ref{lem:long-exterior-prefixes} and Theorem~\ref{thm:long-exterior-graft}: that argument in the last-connector regime needs only $p\ge5$.

If $m>0$, complete the first $r$ short targets, for a choice $1\le r\le m$. Take the connector prefix exactly $p$, followed by the remaining side prefixes $v_{r+1},\ldots,v_{n-1}$ satisfying
\[
 6\ge v_{r+1}\ge\cdots\ge v_{n-1}\ge1,
 \qquad v_i<A_i\quad(i>r).
\]
The $n-r$ active terminals have the connector first. If only one is active it is the odd maximum. If two are active they end at the ordinary two-port state, and if three are active they end at the canonical three-track state at the even boundary $b\equiv1\pmod3$.

If $m=0$, take $r=0$ and the same bound on the $n-1$ side prefixes. In $G,L,K,Z_q$ use the ordinary two-port or canonical three-port state. In $O,J$ use the common-profile selectable family $B^{(n)}_{b\bmod210}$: the same profile realizes every prescribed selectable state at its determined boundary, on the starts in the corresponding mask. For $O,k=4,p=5,6,m=0$ there is also a one-block alternative: a common shorter profile has connector length $p-3$ and its three side prefixes at most three. It is followed by a selectable four-track block reaching any prescribed final state at the boundary twenty-four labels later. The length profile is fixed independently of the desired final state.

In old-interval forms the masks lie in their usual start class. In new-root forms there are three masks, for the actual unit and three-edge tails and the nominal longer odd-tail start. All admitted edges have prime support among the primes at most thirteen, and all old labels are preserved. On each of these certified start masks the complete exterior graft exists, using the specified actual targets and arbitrary positive far-arm lengths. No assertion about the complement of a mask is made by this lemma alone.
\end{lemma}
\begin{proof}
The independent groups are specified by the local form, $k,p$ and the fixed list $(A_1,\ldots,A_m)$; the unbounded targets are represented by the lower bound seven. There are $2304$ groups, including the $28$ common-profile groups. Mark any possible outward index in $O,J$, up to permutation of equal fixed targets; the other forms have no marked index. These give $4022$ marked groups. The exact mask audit uses $963554$ rows and $106596490$ marked residue-tail requirements. After the one-block supplementation described below, all but $328332$ are covered; every omitted requirement is at $p=0$.

The records of \texttt{short\_exterior\_prefixes.jsonl.gz} give the odd list in stem and fixed-outward order following the old terminals or new root, then the $r$ completed sides, the connector prefix and the other sides. Their even list follows the same triangle order, and the plain-path offsets are appended in their respective parity lists. When $p=0$ the connector terminal is the stem end itself, with no new connector vertices; it is distinct from the other active terminals. For every record the checker \texttt{verify\_short\_exterior\_prefixes.py} tests the new-label permutations, old labels, allowed lengths, actual output state and edge masks. In particular the outward index is applied to the actual first-triangle origin edges of the marked side, not assumed from the old source of a permutation. All other origin edges are checked at the stem end.

For an ordinary group take the union of valid masks. For a common-profile group first choose a length profile and a residue of the boundary modulo $210$. Intersect the unions of valid masks for every required selectable state of that boundary, and only then union over profiles. For the one-block alternative, instead intersect, over every desired final state, the union of its certified predecessor masks at that same profile, using the one-block transfers of Lemma~\ref{lem:mixed-interior-prefixes}. The existing $p=2,3$ records with side prefixes at most three supply precisely the remaining eight starts for $p=5,6$ in $O,k=4$. The equal block leaves the side lengths at most six, strictly below all three actual targets. In both cases the new-root tail masks use precisely the four seed-tail types and shifts of Theorem~\ref{thm:complete-mixed-connector-interior}; for a common profile the optional extension-eligible unit-tail edge is included in its state-by-state masks before intersection. Thus each resulting mask is a certified set of starts for the whole specified family, not a sampling statement. The same support and period argument applies to every integer start in the respective masks.

The continuing side increments are positive and nondecreasing, since their targets are nondecreasing and their prefixes nonincreasing. With one terminal, finish the two reserved triangles and far arms by the odd-maximum stem-two fork or three-arm graft. With two active terminals apply Theorem~\ref{thm:arbitrary-two-three-transition} for $k=4$, or Theorem~\ref{thm:arbitrary-two-four-opening} for $k=3$. With three active terminals in an ordinary group, necessarily $k=4$, so the canonical state gives the ordered three-to-four opening of Theorem~\ref{thm:ordered-three-four-opening}. In an $O,J$ common-profile group the remaining increments and boundary are already determined by the profile; choose the required selectable state from Theorem~\ref{thm:unrestricted-routed-five-opening}, then the corresponding prefix labeling, and complete the reserved two triangles and all five variable lengths. In every case the old labeling and any plain path are unchanged. The earlier reserved labels for a longer plain tail can be prepended at the certified leaf as before.
\end{proof}

We now describe the direct fallback cores. This separates the prefix coverage from the finite conditions needed for arbitrary lengths, avoiding the need to bound the actual nonconnector targets in the unresolved start classes.

\begin{lemma}[Marked direct exterior cores and complete short-connector masks]\label{lem:short-exterior-direct}
For every local form and $1\le c\le8$, let $s=5$ in $O,J$ and $s=4$ in $G,L,K,Z_q$. There are $s$ variable exterior lengths in the complete two-branch core. Sort the required lengths as $T_1\le\cdots\le T_s$. Mark the origin of each arm: code $0$ denotes the variable outward arm, present exactly once in $O,J$ and absent otherwise; code $1$ denotes a near arm at the first branch, of which there are $k-2$; code $2$ denotes a far arm at the second branch, of which there are $6-k$. Within each group of equal fixed targets use nondecreasing origin codes.

Use the following finite length regimes for a direct core, with $n_p$ active ports at the end.
\begin{enumerate}
\item[$n_p=0$.] If $T_s\le4$, complete all lengths exactly.
\item[$n_p=1$.] If $T_{s-1}\le4<T_s$, complete the first $s-1$ and choose the last prefix of length at most five at the odd maximum.
\item[$n_p=2$.] If $T_{s-2}\le4<T_{s-1}$, complete the first $s-2$, with last two prefixes $(u,v)$ satisfying $1\le v\le\min(u,2)$ and $u\le5$.
\item[$n_p=3$.] If $T_{s-2}\ge5$ and $T_{s-3}\le6$, complete the first $s-3$. Let $R\in\{5,6,7\}$ be congruent to $T_{s-2}$. Take the last three prefixes $(r,u,v)$ satisfying
\[
 1\le r\le R,\quad r\equiv R\pmod3,\qquad
 1\le v\le u\le r,\quad v\le r-3.
\]
\item[$n_p=4$.] If $T_{s-3}\ge7$ and either $s=4$ or $T_1\le6$, complete the first $s-4$. Let $R\in\{7,8,9\}$ and $S\in\{4,5,6\}$ be congruent to $T_{s-3},T_{s-2}$. Use the last four prefixes $(r,u,v,w)$ with
\[
\begin{aligned}
1\le r&\le R, & r&\equiv R\pmod3,\\
1\le u&\le r+((S-r)\bmod3),& u&\equiv S\pmod3,\\
1\le w&\le v\le u,& w&\le u-3.
\end{aligned}
\]
\item[$n_p=5$.] Otherwise $s=5,T_1\ge7$. Use $R\in\{7,8,9\}$, $S,U\in\{4,5,6\}$ congruent to the first three targets. The prefixes $(r,u,v,w,z)$ satisfy
\[
\begin{aligned}
 1\le r&\le R, &r&\equiv R\pmod3,\\
 1\le u&\le r+((S-r)\bmod3), &u&\equiv S\pmod3,\\
 1\le v&\le u+((U-u)\bmod3), &v&\equiv U\pmod3,\\
 1\le z&\le w\le v, &z&\le v-3.
\end{aligned}
\]
\end{enumerate}
The output active terminals are the last $n_p$ in order, with the last at the odd maximum and the ordinary nested entry relations for two through five active terminals. For $n_p=5$ the enlarged five-track entry is permitted only if $r\le R-3$.

For each marked group there is a direct-core mask which, together with the prefix mask guaranteed uniformly over all actual lengths in that group, covers the entire required start class. In new-root forms this holds separately for the unit, actual three-edge and longer odd-tail masks, with the support bound and prepending conditions as before. In particular the direct and prefix constructions together supply every positive length profile at every required start.
\end{lemma}
\begin{proof}
A direct seed consists of the stem, the fixed outward arm if present, the whole connector of length $c$, and all $s$ positive exterior prefixes, with the old terminals or new root and the selected plain tail as in the local form. Its new order is
\[
 N=2(d+q+c+\textstyle\sum_i\ell_i)+\begin{cases}0,&t_0=0,\\ |t_0|+1,&t_0\ne0.\end{cases}
\]
The odd and even lists have exactly the corresponding vertex and triangle order, followed by the plain-path offsets. For every arm the two initial origin edges are checked against each of the three appropriate possible origins separately. The mask for a code word uses the actual origin pair at each arm. The internal arm, stem, fixed outward, connector and plain-path edges are common. The checker \texttt{verify\_short\_exterior\_cores.py} verifies the offset permutations, actual old labels, admissible finite profiles, supported gcd masks, and terminal state at the new boundary independently from discovery, including the restriction on enlarged five-track entries.

We explain how the prefix masks to be supplemented are determined independently of the direct records. Cap actual sorted targets at seven, writing $C_i=\min(T_i,7)$; the value seven represents any length at least seven. For each finite direct regime enumerate all the compatible nondecreasing capped vectors. In the exact positions the entries are fixed. In the active positions their lower bound is five in regimes 1--3 and seven in regimes 4--5, and also at least the previous fixed entry if present. In regime 3 an active first entry below seven must have the specified residue $R$. These rules include every actual capped vector of the regime. For each marked origin code extract, in order, its non-far targets. From the capped vector the fixed short-side list for Lemma~\ref{lem:short-exterior-prefix-masks} is determined, as is the outward index up to interchangeable equal short targets. For $p\ge5$ if all those targets are at most $p$, use the full required mask by the last-connector argument. For other profiles use the corresponding certified prefix masks. Intersect the resulting masks over all compatible capped vectors. Thus the intersection is guaranteed for \emph{every} actual target assignment of this marked direct group, not merely a preferred representative. When $c=1$ use the empty prefix mask.

The direct certificate \texttt{short\_exterior\_cores.jsonl.gz} is required precisely for the finite groups for which a required start class is not already completely covered by these intersections. Its checker independently derives all groups, their allowed profiles and marks, and the missing residue-tail requirements from Lemma~\ref{lem:short-exterior-prefix-masks}. The number of potential base groups is $7760$. The independent mask computation leaves exactly $1873$ required direct groups: $970$ for $c=1$ and $903$ for $c=2$. Their respective required marked-group counts are $21290$ and $7593$, with $553142590$ and $93676672$ marked residue-tail requirements. For $3\le c\le8$ the preceding prefix masks already cover all requirements. For each required group it takes the union of the actual direct-core masks and the guaranteed prefix masks, separately for each mark and each tail regime. The unions are full in every required class. Only even starts need be checked, and all differences and state constraints have the common period $30030$. This proves the coverage assertions for every relevant integer start.

For completeness the retirement inequalities do not impose any upper bound on the actual lengths. In the two-port regime the increments are ordered nonnegative and the last at least three. In the three-port regime the first active increment is a nonnegative multiple of three; after equal growth and its retirement the last increment is still at least three, since the final seed length is at most $r-3$. In the four- and five-port regimes use the least integer at least the previous prefix with the next prescribed residue. It is at most the difference of the two consecutive actual targets plus the previous prefix, so the increments are nondecreasing, nonnegative and the first $n_p-2$ are multiples of three. The final increment exceeds the increment of the third-last port by at least three. Thus Theorems~\ref{thm:four-track-retirement} and~\ref{thm:five-track-retirement} apply to their respective regimes. An enlarged five-track state is used only if the first increment is at least three, so a complete common growth block brings it into the ordinary relation before any retirement. The exact and one-port regimes are immediate, using no new labels or consecutive triangles as appropriate. The supported prime differences are preserved throughout the extensions and any plain-tail prepending. This establishes the assertion for all actual lengths.
\end{proof}

\Needspace{5\baselineskip}
\begin{theorem}[Unrestricted exterior grafts for every positive connector]\label{thm:all-short-exterior-grafts}
Every local form $O,J,G,L,K,Z_q$ admits the complete extension for arbitrary positive connector length and positive variable exterior lengths. All old labels are preserved; new-root forms have an arbitrary positive odd plain-tail length. The new labels form the stipulated consecutive interval, and every introduced edge difference is supported on primes at most thirteen.
\end{theorem}
\begin{proof}
For $c\ge9$ use Theorem~\ref{thm:long-exterior-graft}. For $1\le c\le8$ choose the finite marked group from Lemma~\ref{lem:short-exterior-direct}. If the guaranteed prefix mask applies, Lemma~\ref{lem:short-exterior-prefix-masks} and the last-connector argument complete the actual targets. Otherwise the direct mask covers the required start and the direct lemma completes them. The old and new labeling intervals intersect exactly at the specified old terminals. The tail alternatives and prime support are those verified in the two lemmas.
\end{proof}

\begin{theorem}[Complete mixed-degree triangular expansion classification]\label{thm:mixed-degree-all-roots-complete}
Let $T$ be a tree with exactly one vertex of degree three, exactly one vertex of degree four, and all other degrees at most two. For every original root $w$ and every positive plain-tail length $t$, with no restriction on the connector length or any exterior-arm length,
\[
 H(T,w;t)\text{ is uniformly prime}\quad\Longleftrightarrow\quad t\text{ is odd}.
\]
Equivalently, within this class uniform primality is characterized by
\[
 \alpha(H(T,w;t))\ge\left\lceil |V(H(T,w;t))|/2\right\rceil.
\]
In positive cases $4\le\tau(H(T,w;t))\le30030$.
\end{theorem}
\begin{proof}
The closed connector, including both branches, is completely classified by Corollary~\ref{cor:mixed-closed-connector}. Any other original root lies on an exterior arm. The root-position reduction in Theorem~\ref{thm:mixed-exterior-long} uses solely the seven local forms: the adjacent and leaf cases, the one-port chain prefix in the longer inward-stem regime, the two-port initial table, its one-port replacement pairs, and the two fixed outward-arm cores. That reduction has no dependence on the connector length other than the invocation of Theorem~\ref{thm:long-exterior-graft}. Replacing it by Theorem~\ref{thm:all-short-exterior-grafts} therefore treats every remaining root, with arbitrary positive connector length. The triangular-block independence bound excludes even tails; on an odd tail the triangle third vertices and alternating plain-path vertices form an independent half. Signed reflection and the supported-difference period give the upper template bound, while Proposition~\ref{prop:triangular-branch-template-lower} gives the lower one.
\end{proof}

\begin{corollary}[Triangular cacti with mixed branching degrees six and eight]\label{cor:triangular-cactus-mixed-complete}
Let $H$ be a connected cactus all of whose blocks are triangles, or the one-vertex graph. Suppose the degrees greater than four in $H$ consist of at most one degree-six and at most one degree-eight vertex. Attach a positive-length plain terminal path at any vertex of $H$, forming $G$. Then
\[
 G\text{ is uniformly prime}\quad\Longleftrightarrow\quad
 \alpha(G)\ge\left\lceil |V(G)|/2\right\rceil.
\]
All triangular-block counts, separating chain lengths, and the terminal-path attachment position and length are unrestricted.
\end{corollary}
\begin{proof}
Use the admissible-core reduction in the proof of Corollary~\ref{cor:triangular-cactus-degree-five}: a trivial core gives a path, and otherwise an admissible graph is the triangular expansion of a rooted tree with its original odd terminal length. If both branching degrees occur, apply Theorem~\ref{thm:mixed-degree-all-roots-complete}; otherwise the tree has at most four leaves and Theorem~\ref{thm:four-leaf-triangular-all-roots} applies. The independence inequality is necessary in every uniformly prime graph.
\end{proof}

There are three base-tree branch types with exactly five leaves. The single degree-five vertex is completely treated in Theorem~\ref{thm:five-spider-triangular-all-roots}; Theorem~\ref{thm:mixed-degree-all-roots-complete} completes the degree-three and degree-four case. The type with three degree-three branching vertices is studied in the next subsections.

\section{Three degree-three branches: branch-vertex roots}\label{nav:sec:triple-branch-roots}

Write the three branching vertices of the base tree as $A,B,C$ in their order along the branch path. Let $d=\operatorname{dist}_T(A,B)$ and $e=\operatorname{dist}_T(B,C)$. Write $R,S$ for the exterior lengths at $A$, $U,V$ for those at $C$, and $L$ for the single exterior length at $B$. Each of these seven lengths is positive. We develop preparations that retain the necessary terminal labels before the second branching operation.

\begin{lemma}[Three-arm preparations with a reserved outer fork]\label{lem:triple-branch-preparation}
Begin at a new root with a plain path of arbitrary odd positive length and three triangular arms of prescribed target lengths $X\le Y$ and $p\ge1$, on an even-start interval. Regard the third arm as the connector prefix, reserving two further triangles beyond it. There is a labeling up to that prefix, with all original vertices odd and the same prime support bound as before, of one of these forms:
\begin{enumerate}
\item both side arms are complete, and the connector terminal is the odd maximum;
\item one side is complete, while the connector terminal and the other side terminal are $b-3,b-1$ at an even boundary $b\equiv1\pmod3$; the remaining side increment is positive;
\item both sides have positive remaining increments in nondecreasing order, and the three terminals, connector first, are the canonical state $b+q(b),b-3,b-1$ at such a boundary.
\end{enumerate}
If $X\le \max(6,p)$, one of the first two forms suffices. If $p\ge3$ and $X\le p<Y$, or if $1\le p\le2$, $X\le6<Y$, the second form can be used with $X$ complete and the $Y$-arm strictly unfinished. More generally for $p\ge1$, $Y>\max(6,p)$, any completion of just one side in this construction completes $X$ only. When the third form is used, each side prefix is at most $\max(6,p)$, is positive, and the prefixes are nonincreasing in the side-target order.
\end{lemma}
\begin{proof}
First use the usual unit or three-edge minimum-leaf seed tail, prepending the earlier consecutive labels in the latter case to obtain the actual odd length. In the case $Y\le p$ apply the central three-arm construction of Theorem~\ref{thm:complete-three-track-root}, ordering the connector last. Its one-port seed and two-track exit finish the designated last arm at the odd maximum. If the shortest arm is a unit arm, use type $B$ from Lemma~\ref{lem:branching-triangle-seeds} and the longer-arm completion of Lemma~\ref{lem:branching-two-track-completion}, choosing the connector as the longer of the other two arms; the unit tail of this construction can be extended at its minimum leaf. This gives form 1.

Suppose next $X\le p<Y$ and $p\ge3$. For $p=3$, the exact short-middle case $k=3,j=1$ in Lemma~\ref{lem:mixed-degree-prefixes} completes $X$ and gives the connector prefix $p$ and a side prefix at most $p$ in the two-port state. For $p\ge4$ use the ordinary groups $k=3,j=1$ of that lemma. If $X\le6$, it is exact, and the connector prefix $p_0\in\{4,5,6\}$ is taken congruent to $p$. If $X\ge7$, take the prescribed $r$ for the first target, with $X-r$ a nonnegative multiple of three; the connector prefix $p_0\equiv p\pmod3$ satisfies
\[
 p_0\le r+((p-r)\bmod3)\le p-X+r.
\]
Grow the three tracks by $X-r$ and retire the completed first side; in the exact case this growth is absent. The remaining connector and side tracks grow equally until the connector length is $p$, since the remaining increment is a nonnegative multiple of three. The last side has prefix at most $p$, hence is strictly unfinished. These cases give form 2.

For $p=1,2$ in the remaining cases with $X\le6$ and $Y>p$, apply part 2 of Lemma~\ref{lem:short-mixed-prefixes} for $k=3$. If $p=3,4,5$ and $p<X\le6$, apply the same part with $A_1>p$. At least the shorter side is completed; if the other side also is completed, the remaining connector is at the odd maximum. Otherwise there are precisely two active terminals, connector first, with positive side remainder. If $Y>6$, that side cannot be completed by this prefix. For $p\ge6,X\le6$ the earlier cases apply. This proves all assertions where $X\le\max(6,p)$.

The remaining cases have $X>\max(6,p)$, so both sides are at least seven and exceed $p$. For $p\ge4$ take the connector-first prefix of Lemma~\ref{lem:double-branch-prefixes} with representative $p_0\in\{4,5,6\}$, and grow all three tracks equally by $p-p_0$. The connector reaches $p$, and the two side prefixes are nonincreasing and at most $p$. The canonical state is preserved by these blocks. For $1\le p\le3$ take the common-profile prefix of part 1 of Lemma~\ref{lem:short-mixed-prefixes}, for $k=3,m=0$. The canonical state belongs to every required selectable family at its actual boundary: explicitly, the 35 sets $B^{(3)}_j$ from the outputs of the three-track routes in Lemma~\ref{lem:three-four-routing} contain $(q(j),-3,-1)$, as is checked directly in \texttt{three\_direct\_routes.json}. There is no exceptional start for positive $p$. Select this canonical state with the same seed profile. Both side prefixes are positive, nonincreasing and at most six, so the remaining increments are positive and ordered. This gives form 3. In all cases the indicated plain-leaf prepending, if required, may be postponed until the entire triangular extension is complete.
\end{proof}

\begin{theorem}[Unrestricted outer-branch roots in two connector regimes]\label{thm:triple-outer-root-regimes}
Let $w=A$, and suppose $d\ge3$. Put $p=d-2$. For each of the following two conditions, $H(T,w;t)$ is uniformly prime if and only if $t$ is odd, with $4\le\tau\le30030$ in positive cases:
\[
 \min(R,S)\le\max(6,p),\qquad\text{or}\qquad
 e-2\ge\max(R,S,L,5).
\]
The other lengths are arbitrary positive integers. By symmetry the corresponding result holds with $w=C$.
\end{theorem}
\begin{proof}
Necessity is the triangular-block independence bound. For odd $t$ use an even start by signed reflection. Apply Lemma~\ref{lem:triple-branch-preparation} to the root exterior arms $R,S$ and the first connector prefix $p$. In form 1 use Corollary~\ref{cor:four-leaf-local-graft} at its odd maximum: the two reserved stem triangles reach $B$, where the side of length $L$ and connector of length $e$ lead to the two arms at $C$. In form 2 use configuration $O$ of Theorem~\ref{thm:exterior-double-graft}. Its two-stem part goes from the lower terminal to $B$, and its outward arm is the unfinished exterior arm at $A$; its side at $B$, connector to $C$ and the two far arms give exactly the remaining graph. This completes all lengths in the first stated regime.

Otherwise form 3 may be needed. Let the two residual exterior lengths at $A$ be $X'\le Y'$. When $e-2\ge\max(R,S,L,5)$, the four lengths $X',Y',L,e-2$ are all positive and the last is a largest one, at least five. Apply configuration $P$ of Theorem~\ref{thm:ordered-three-four-opening}, with the first two joining their old ports in order, and the last two at the new branch $B$. Its seed regimes 1--4 finish a designated largest arm at the odd maximum, by the one-port continuation or the ordered nested retirement and two-track exit; ties can be ordered with the connector last. In the exceptional substitutions the same two-port exit is used. The exact seed regime 0 is excluded by $e-2\ge5$. Thus the second connector prefix reaches its exact prescribed length at the odd maximum. The remaining two triangles and the outer arms $U,V$ are supplied by Theorem~\ref{thm:triangular-rooted-fork-extension}. Every step preserves the original labels, introduces exactly the new labels, and retains the supported differences. The lower template bound follows from Proposition~\ref{prop:triangular-branch-template-lower}; periodicity and reflection give the upper bound.
\end{proof}

\begin{theorem}[Middle-branch roots with a short side or a dominant connector]\label{thm:triple-middle-root-regimes}
Let $w=B$, and orient the outer branches so that $3\le d\le e$. Put $p=d-2$. The complete odd-tail classification and the bounds $4\le\tau\le30030$ hold if any of the following conditions holds:
\begin{enumerate}
\item $e\ge7$ and $L\le\max(6,p)$;
\item $p\ge3$ and $L\le p$;
\item $e-2\ge\max\{L,\max(6,p)+\max(R,S,5)\}$.
\end{enumerate}
No other bound on the outer exterior lengths is imposed.
\end{theorem}
\begin{proof}
As above assume odd $t$ and an even start. In the first two regimes apply Lemma~\ref{lem:triple-branch-preparation}, with side lengths $L,e$ in that order and connector prefix $p$. In each case $L<e$, and the $e$-arm is strictly unfinished: in regime 1 it exceeds six and $p$, so the prefix cannot complete it; in regime 2 the specified middle prefix completes $L$ and leaves a prefix of the $e$-arm at most $p$. The conclusion is form 2, with connector first and the remaining connector toward $C$ second. Configuration $F$ of Theorem~\ref{thm:reserved-connector-completion} adds the reserved two stem triangles to $A$ and the remaining positive connector distance to $C$ from the other old port, and both pairs of exterior arms. There is no restriction on that remaining distance.

In regime 3 treat $L$ and $e-2$ as side targets of the preparation, with the second connector intended to stop two triangles before $C$. Its target exceeds both six and $p$, so it remains active. If $L$ is completed, apply the same configuration $F$ with the remaining $C$ distance including the two reserved triangles. Otherwise use form 3 and configuration $P$ of Theorem~\ref{thm:ordered-three-four-opening}. The ordered two residual side increments have the connector toward $C$ last; that residual is at least $e-2-\max(6,p)\ge\max(R,S,5)$. Hence among the four arms of the opening (the two residuals and the two new arms at $A$), its length is a largest and at least five. As in the preceding proof it finishes at the odd maximum. The stem-two fork extension completes $C$ and its two arms. The parity obstruction, support period and reflection give the conclusions for all tail lengths and both starting parities.
\end{proof}

\begin{theorem}[Outer exterior roots with an arbitrary second connector]\label{thm:triple-outer-exterior-long}
Suppose $w$ lies on an exterior arm at the outer branch $A$, at distance $D\ge1$ from $A$ and remaining distance $Q\ge0$ from its leaf. If $d\ge3$ and either $Q=0$ or $D\ge Q+2$, then for every positive length of the other exterior arms, every $e\ge1$ and every $t\ge1$, $H(T,w;t)$ is uniformly prime if and only if $t$ is odd. In positive cases $4\le\tau\le30030$.
\end{theorem}
\begin{proof}
Use the initial configurations $I,L$ of Lemma~\ref{lem:four-leaf-short-seeds} at $A$. If $Q=0,D\ge2$, label the plain path from its leaf and then $D-2$ consecutive triangles, ending at an odd maximum. This gives $I$. If $Q=0,D=1$, use $L$ with a unit or three-edge seed tail. If $Q>0,D\ge Q+2$, first label $C(Q,D-2;t)$ as in Theorem~\ref{thm:four-leaf-triangular-roots}, with the larger stem-direction terminal at the odd maximum, then use $I$. Let $A_1$ be the other exterior length at $A$ and $p=d-2\ge1$.

If $A_1\le p$, use the corresponding rooted fork construction with side lengths $A_1,p$ from the proof of Theorem~\ref{thm:four-leaf-long-complete}. Its longer arm terminates at the odd maximum. Corollary~\ref{cor:four-leaf-local-graft} then adds the last two $A$--$B$ triangles and the complete two-branch remainder at $B,C$. If $p<A_1$, prepare the two-port prefix of Lemma~\ref{lem:four-leaf-prefixes}, including the equal two-track growth for $p\ge5$ exactly as in Theorem~\ref{thm:four-leaf-long-complete}. The connector has length $p$ and is at the lower port, the other side has length $s_0$ (including any equal growth). If $s_0<A_1$, configuration $O$ of Theorem~\ref{thm:exterior-double-graft} completes the entire remainder, including the unfinished exterior side at $A$. If $s_0=A_1$, append the triangle $b-3,b,b+1$ at the lower port. At the new odd maximum the boundary $b+2$ is zero modulo three, so configuration $K$ of the same exterior-graft theorem supplies the single remaining stem triangle to $B$ and both remaining branches. If $s_0>A_1$, inspection of the small-prefix table leaves exactly the possible pairs $(d,A_1)=(3,2),(3,3),(3,4),(4,3),(4,4)$, because $d\ge3$. These are the one-port prefixes of part 1 of Lemma~\ref{lem:four-leaf-prefixes}. Use their connector maximum, followed by the four-leaf local graft. This completes all possibilities without any constraint on $e$ or the other exterior lengths. The plain-tail prepending, support, reflection and parity obstruction give the result.
\end{proof}

\subsection{The adjacent three-branch core at every root}

The case $d=e=1$ is not a mixed-degree core: the three original attachment vertices must remain distinct. Its finite reduction nevertheless uses the same five-track retirement mechanism. In addition to the two branch-root configurations, use the seven initial exterior-root forms $O,J,G,L,K,Z_1,Z_2$ of Theorem~\ref{thm:all-short-exterior-grafts}, but let the stem reach the first of three degree-three branching vertices rather than a mixed-degree branch. If it reaches $A$ or $C$, the two connector triangles continue serially to the other branches; if it reaches $B$, the two connector triangles leave that middle vertex separately. The old terminals and the fixed outward arm, if present, have exactly the same meaning as in those seven forms. We call these the outer and middle versions of an exterior core.

\begin{lemma}[Marked adjacent triple-branch seeds and their completion]\label{lem:triple-adjacent-seeds}
Suppose both connectors have length one. On an even-start interval attach a plain path of arbitrary odd positive length either at $A$ (or $C$), or at $B$. There is a coprime labeling for arbitrary positive exterior lengths, with all original vertices odd and all edge differences supported on the primes at most thirteen.

In each outer or middle version of the seven exterior configurations the corresponding graft also exists for arbitrary positive variable arm lengths. Old labels are preserved, and, in the new-root configurations, the plain path can have arbitrary positive odd length. In every case the introduced labels form precisely the specified next consecutive interval and have the same edge-difference support bound.
\end{lemma}
\begin{proof}
For a branch root the variable lengths consist of the five exterior arms, so use $s=5$. Order them nondecreasingly, and mark each by the origin code $0,1,2$ for the root and the successive connector endpoints, where in the middle configuration both connectors originate at the root. The origin multiplicities are $(2,1,2)$ at an outer root and $(1,2,2)$ at the middle root. For an exterior configuration there are $s=5$ variable arms in $O,J$, one of which is the outward arm, and $s=4$ otherwise. Use origin codes $0,1,2,3$ for the outward arm, the branch reached by the stem and the branches reached by the two connector triangles. At an outer first branch their multiplicities are $(1,1,1,2)$ in $O,J$ and $(0,1,1,2)$ otherwise. At a middle first branch the multiplicities are $(1,0,2,2)$ and $(0,0,2,2)$ respectively. Code $0$ is applied at the outward origin rather than the branch. The two outer branches of a middle-root or middle-stem configuration may be interchanged since both connectors have length one. Among equal fixed target lengths the codes may be sorted, carrying the arm origin along with the length. In the middle configurations take the lexicographically smaller code word after the interchange and reordering of equal fixed targets. These symmetries preserve the full rooted graph.

In every case use the six exact length regimes of Lemma~\ref{lem:short-exterior-direct}, with $s=4$ or $5$ as above. Thus the seed lengths of completed short arms are fixed and the other lengths range over the stated finite residue representatives. The last active terminal, when there is at least one, is the odd maximum; the last two, when applicable, are the two last odd labels at a boundary one modulo three. The ordinary nested relations are required for the remaining active terminals, with the enlarged five-port entry allowed only if the first active prefix is at most $R-3$ in regime 5. Here $R$ is the least representative at least seven of the residue of the first target. These conditions are imposed at the actual boundary of each seed.

The independent checker \texttt{verify\_triple\_branch\_cores.py} derives the $510$ branch-root groups, $7963$ marked groups, and $358693335$ start-tail requirements from these length regimes. Its certificate \texttt{triple\_branch\_cores.jsonl.gz} contains $711193$ verified rows. For each row the odd list begins with the root followed by the two connector endpoints, then the successive original vertices of the five arms and the odd plain-path vertices; the even list has the corresponding triangle-third vertices and even plain-path vertices. The checker reconstructs both connector triangles with their actual incidence, verifies the entire offset permutations and terminal constraints, and checks the common edge masks. For each arm, its internal edges are common; its two edges joining the actual origin are checked separately for each permitted origin, and the code word selects the correct pair of edges. In particular, it does not assume a labeling of a mixed-degree graph also labels a three-branch graph. It verifies the union of all valid masks in every marked group, covering the entire required class modulo $30030$.

For the exterior cores, the corresponding checker \texttt{verify\_triple\_exterior\_cores.py} derives the $1940$ groups and $30428$ marked groups, ranging over all seven forms and both possible branch positions. The certificate \texttt{triple\_exterior\_cores.jsonl.gz} gives the templates in the order of the old ports or new root, the stem, fixed outward arm, two connector triangles, variable arms and plain path. The old start classes are one modulo three in $O$, zero modulo three in $K$, and all even starts in the remaining forms. There are 2125232 rows and 789388600 required start-tail cases. As for the branch-root records, the checker independently tests all shape edges, offset permutations, required terminal state, old labels and the selected origin masks. Every required residue class is completely covered. No restriction on the actual targets is obtained from the finite seed bounds: all larger targets belong to the appropriate retirement group.

For a new-root row the signed seed-tail lengths are $1,3,-3,5$. As in Lemma~\ref{lem:short-exterior-direct}, the three-edge minimum-leaf seed covers both the actual three-edge and nominal longer-tail class; a free three-edge seed covers the actual three-edge class only. An extension-eligible unit-tail seed at a start two labels later also covers these two classes, and a five-edge minimum-leaf seed at a start two labels earlier covers the longer-tail class. The checker computes each mask separately, including the optional prepending edge for the unit seed. Prepending the earlier even number of labels consecutively at the certified leaf then realizes the actual odd tail. All support and state periods divide $30030$, so the certificate checks apply to every integer start in the required class.

To complete the exterior lengths, apply the retirement proof of Lemma~\ref{lem:short-exterior-direct}. In the exact group no extension is needed; in the one-port group continue consecutively at the odd maximum. In the two-port group the residuals are nonnegative, ordered and the last at least three. In the remaining groups the first $n_p-2$ residuals are nondecreasing nonnegative multiples of three and the last exceeds the third-last by at least three. This follows from the representative inequalities of that lemma, independently of the origin codes. The nested three-, four-, and five-port growth and retirement theorems apply, including the enlarged entry when its first increment is at least three. This makes the variable arms arbitrarily long, while the two connector triangles and initial pieces remain unchanged. All extensions use fresh labels and preserve the tail and old labeling. This proves both assertions.
\end{proof}

\begin{theorem}[All original roots of the adjacent three-branch topology]\label{thm:triple-adjacent-all-roots}
Let $T$ have exactly three degree-three vertices in order $A,B,C$ on its branch path, no vertex of higher degree, and suppose $d=e=1$. Then for every original root $w$, every positive exterior-arm length and every positive $t$,
\[
 H(T,w;t)\text{ is uniformly prime}\quad\Longleftrightarrow\quad t\text{ is odd}.
\]
Equivalently uniform primality is characterized by $\alpha(H(T,w;t))\ge\lceil |V(H(T,w;t))|/2\rceil$. For the positive cases $4\le\tau\le30030$.
\end{theorem}
\begin{proof}
The triangular-block independence bound gives necessity. For odd $t$, use signed reflection to take an even start. If the root is at a branching vertex apply the first part of Lemma~\ref{lem:triple-adjacent-seeds}. Since both connectors have length one there is no strict interior connector vertex. Every other original root is on an exterior arm. The root-position preparation in the proof of Theorem~\ref{thm:mixed-exterior-long} depends only on the distance $D$ from the root to its nearest branching vertex and the remaining outward distance $Q$. Its consecutive paths, triangular chains, two-port prefixes, exceptional one-port prefixes, and fixed outward-arm configurations give exactly one of the seven initial exterior forms. They do not depend on the later branching pattern. Replace the mixed-degree graft by the corresponding outer or middle version in Lemma~\ref{lem:triple-adjacent-seeds}; the remaining four exterior arms and, if unfinished, the outward arm have their actual lengths. This completes all roots. The supported differences and signed reflection give the upper template bound, and Proposition~\ref{prop:triangular-branch-template-lower} the lower one. The independent-half equivalence follows as before from all triangle third vertices and the alternating tail vertices in the odd case.
\end{proof}

These results treat the entire adjacent three-branch topology and unbounded additional connector regimes. The unrestricted three-branch classification also requires the connector-interior roots when at least one connector is longer than one, and the remaining branch and exterior root regimes outside the hypotheses above.

\subsection{A three-terminal graft with two further degree-three branches}

After form 3 of Lemma~\ref{lem:triple-branch-preparation}, the three old odd terminals have offsets $q(a),-3,-1$ from the next unused even label $a\equiv1\pmod3$. From the first terminal a stem of two triangles is to reach $B$, and one positive-length arm is to continue from each of the other two terminals. At $B$ there is one side arm and a positive connector of length $c$ to $C$, at which two further exterior arms start. The two old continued-arm increments are in nondecreasing order along their ports. The task is to label this five-variable graft while preserving all old labels.

\begin{lemma}[Long prefixes for the three-terminal two-branch graft]\label{lem:triple-p-long}
In the preceding configuration let $c\ge9$ and $p=c-2$. Suppose at least one of the three nonconnector targets is at most $p$. Alternatively suppose $c\ge12$ with no restriction on these targets. Then the entire extension exists on the next two labels per new triangle, with all original vertices odd and all new edge differences supported on primes at most thirteen. The case when all three nonconnector targets are at most $p$ also holds for $p\ge5$.
\end{lemma}
\begin{proof}
Sort the three side targets $A_1\le A_2\le A_3$, locating the single arm at $B$ by its index. The other two in their sorted order continue from the old ports $a-3,a-1$. Sort the connector prefix $p$ among them, with equal side targets placed before the connector. Let $j$ be the number of side targets at most $p$. Use the four-variable length domains of Lemma~\ref{lem:long-exterior-prefixes}, for the $n=4$ ordinary middle and last-connector cases, with the connector in position $j+1$ (or last when $j=3$). The initial stem now leaves $a+q(a)$ rather than the lower port of $O$. For each of the other three positions choose which one leaves $B$; the remaining two leave $a-3,a-1$ in their order. Both old-terminal possibilities are checked separately: $q(a)=-5$ for $a\equiv184\pmod{210}$ and $q(a)=-9$ otherwise in the required class.

The file \texttt{triple\_p\_long.jsonl.gz} gives $462$ seed groups with $1386$ marks and $64176$ rows. The verifier \texttt{verify\_p\_long.py} reconstructs the new shape with exactly three old labels, derives the allowed length profiles, checks all prefix terminal states and offset permutations, and evaluates the common and actual origin-edge masks. All $3468465$ required start classes are covered. In the middle case $j=1,m=1$, where the first side target is fixed at most six, the additional restricted masks with connector prefix representative at most $P_0$ cover all $270270$ restricted requirements. Thus the final three-track growth needed for $p=7,8,9$ is available, not merely a zero-length ordinary entry. State and gcd masks are periodic modulo $30030$.

The retirement and growth arithmetic is exactly that of Theorem~\ref{thm:long-exterior-graft} for $n=4$, with first branching degree four and second branching degree three in the count of active tracks (the three side targets are at three possible origins here). If $j=3$, finish all three sides and the connector at the odd maximum using the last-connector regimes; $p\ge5$ suffices for the last two residuals. The stem-two fork supplies the remaining connector and the far arms. If $1\le j<3$, grow and retire the short side targets in order, as in that proof, reaching the connector prefix $p$ with $4-j$ active terminals. Their remaining side increments are positive and nondecreasing. When two terminals remain, the two-to-three opening completes the reserved two triangles and all remaining side and far increments. When three remain, at least one block of equal three-track growth has brought them to the canonical state: this is guaranteed by the restricted bound just verified for $j=m=1,p=7,8,9$, by $p\ge10$ and the ordinary bound $p_0\le P_0+3$ in that case, or by the subtracted three in the general $j=1$ group with a long retired side. The ordered three-to-four opening applies. Finally if $j=0,p\ge10$, the connector prefix seed length is at most six and is congruent to $p$. The remaining common growth is at least six, divisible by three, and all other side targets exceed $p$. The routed four-to-five opening of Theorem~\ref{thm:unrestricted-routed-five-opening} completes the entire graft. All these operations are local to the active terminals and do not depend on the initial locations of the completed arms. The old labeling is preserved, and all support assertions follow from the certified blocks.
\end{proof}

\begin{lemma}[Short second connectors in the three-terminal graft]\label{lem:triple-p-short}
The three-terminal graft exists for every $1\le c\le11$ and all five positive variable-arm lengths, with the stated ordering of the two old continued arms and the same support and preservation assertions.
\end{lemma}
\begin{proof}
For $c=1$, sort the five actual lengths and use the six retirement regimes of Lemma~\ref{lem:short-exterior-direct}. Mark the two old continued arms by distinct codes $0,1$, in that relative order, the side at $B$ by code $2$, and the remaining two arms at $C$ by code $3$. Equal fixed lengths may be ordered by code, carrying their origins along with them. The old offsets are $q(a),-3,-1$, followed by the stem of two triangles, the whole connector, and the five seed arms in their indicated order. The checker \texttt{verify\_triple\_p.py} independently derives 510 groups, 10584 marked groups and 26486460 requirements, and checks the 391810 rows of \texttt{triple\_p\_cores.jsonl.gz}. The exact unions cover each required start class. The preceding old labels, all actual edges and terminal states are verified separately. The six retirement arguments complete precisely the actual lengths, with the enlarged five-port seed used only if a full initial growth block fits.

For $2\le c\le11$ write $p=c-2$. The short prefix masks have three side targets and one connector prefix. For $0\le p\le6$ choose short-side completions and nonincreasing side prefixes exactly as in Lemma~\ref{lem:short-exterior-prefix-masks}; mark the single side at $B$, the two others being the continued old arms, always in their relative order. A zero-length connector prefix terminates at $B$. For $p\ge5$ and all three side targets at most $p$, use the last-connector case of Lemma~\ref{lem:triple-p-long}. For $7\le p\le9$ with at least one target at most $p$, that lemma also gives the entire extension since $j\ge1$. For common-profile groups with no fixed short side and $p\le6$, the side prefixes are at most six; for $p=4,5,6$ a connector prefix $p-3$ with side prefixes at most three may be followed by a selectable one-block transfer advancing all four tracks by three. For $7\le p\le9$ when all three side targets exceed $p$, use a common profile with connector prefix $p$ and side prefixes at most $p$, or a connector prefix $p-3$ and side prefixes at most $p-3$ followed by the selectable one-block transfer. In every case the actual side targets strictly exceed their final prefixes.

The masks are independently recomputed by \texttt{verify\_p\_short.py}, using the file \texttt{triple\_p\_short.jsonl.gz}. It verifies each row against the actual three old ports and the stem, all origin edges, the allowed length profiles and the specified ordinary or selectable state. In ordinary groups the union of valid masks is used. In common-profile groups first intersect the state masks over every required selectable final state at its determined boundary, taking the union over predecessors when the one-block transfer is used. Only then take the union over profiles, so that the actual residual lengths and boundary are independent of the selected output state. 1000 groups, 311124 rows and 7507500 requirements are checked, with 16816 omitted prefix requirements. The omitted prefix requirements occur only at $p=0$. These are partial masks only; the direct fallback covers the complement. In each valid ordinary or selectable mask the reserved two triangles and all remaining lengths are completed by the corresponding stem-two fork, two-to-three or ordered three-to-four opening, or selectable four-to-five opening, exactly as in Lemma~\ref{lem:short-exterior-prefix-masks}.

For the direct fallback, cap the sorted actual lengths at $\max(7,p+1)$, with the cap representing every actual length at least that value. Enumerate every compatible capped vector of the given finite direct retirement group, including all allowed residues of an active length below seven. For each code word extract the three non-far targets in their order, and the index of code $2$ in this extracted list. For each capped vector use its certified partial prefix mask, or the full long-prefix mask when the capped vector guarantees one of the long/last regimes just described. Intersect over all compatible vectors. This yields a mask valid for every actual length assignment in the finite direct group. The verifier \texttt{verify\_p\_fallback.py} derives the required complementary masks and tests the records of \texttt{triple\_p\_fallback.jsonl.gz}, in the same finite direct regimes as for $c=1$. There are 351 required groups, 3441 marked groups, 333625 rows and 8260287 required cases. Only $c=2$ requires direct fallback; for $3\le c\le11$ the prefix and long/last regimes already cover every required class. The unions of the prefix and direct masks cover the full required class, independently for each code word. The length inequalities and nested retirement argument apply verbatim to these direct cores. Both kinds of construction use only fresh consecutive labels, and no old labels change. This completes the proof for all actual lengths.
\end{proof}

\begin{theorem}[The three-terminal graft with any positive second connector]\label{thm:triple-p-all}
The three-terminal graft described above is possible for every positive connector length and the five arbitrary positive variable-arm increments, ordered along the two continued old ports. All new labels fill the stipulated consecutive interval, old labels are unchanged, and all introduced edge differences have prime support among the primes at most thirteen.
\end{theorem}
\begin{proof}
Use Lemma~\ref{lem:triple-p-short} for $c\le11$, and Lemma~\ref{lem:triple-p-long} for $c\ge12$.
\end{proof}

\begin{corollary}[Outer branch roots with an unrestricted second connector]\label{cor:triple-outer-root-first-long}
For $w=A$, suppose $d\ge3$, or suppose $d=2$, $\min(R,S)\ge2$ and $\max(R,S)\ge4$. Then $H(T,w;t)$ is uniformly prime if and only if $t$ is odd, with $4\le\tau\le30030$ in positive cases. In either regime the second connector and the other exterior lengths are arbitrary. The symmetric assertion holds for $w=C$.
\end{corollary}
\begin{proof}
For $d\ge3$, apply the three-arm preparation of Lemma~\ref{lem:triple-branch-preparation} with the first connector prefix of length $d-2$. Its one- and two-port forms were completed without additional restrictions in Theorem~\ref{thm:triple-outer-root-regimes}. In the three-port form, the two continuing exterior increments are positive and ordered, and the first terminal is two triangles before $B$. Theorem~\ref{thm:triple-p-all} supplies precisely the two reserved triangles, the remaining exterior increments, the side at $B$, the whole connector to $C$ and both far arms. For $d=2$ write $X=\min(R,S)$, $Y=\max(R,S)$, and use the zero-connector-prefix case of Lemma~\ref{lem:short-mixed-prefixes}, with $k=3$. The connector terminal is now $A$ itself. Take the unit seed tail, or the three-edge minimum-leaf seed tail at the shifted start, as before. If both sides are at least seven, choose the canonical state from the selectable family when the common-profile mask applies. If just one side is short, the ordinary prefix completes it and leaves two active ports. If both sides are at most six, the ordinary prefix either completes both or leaves two active ports, except on its explicitly omitted mask. Under $X\ge2,Y\ge4$, the independent audit \texttt{verify\_d2\_outer.py} of those fixed-short-side masks shows that every omitted unit-tail start is zero or $10710$ modulo $30030$, and there is no omitted three-edge-tail start. The other two zero-prefix cases of the lemma have only the possible unit-tail omission at zero. Thus it remains to cover these two nominal unit-tail residues.

At either such even start $a$, give the root offset $1$ and the unit plain leaf offset $0$. If $X=2$, take side prefixes $(1,3)$, with successive original offset paths $(1,7)$ and $(1,3,5,9)$ and triangle third offsets $(6)$ and $(2,4,8)$. If $X\ge3$, take prefixes $(2,2)$, with original paths $(1,3,7)$ and $(1,5,9)$ and third offsets $(2,4)$ and $(6,8)$. Both use exactly offsets $0$ through $9$; all edge differences have the required support and all edges are coprime in both residue classes, as also verified by the checker. The next boundary is $b=a+10\equiv1\pmod3$, with root offset $-9=q(b)$ and side terminal offsets $-3,-1$. Both side increments are positive and ordered, since $Y\ge4$. Use the three-terminal graft. On all other starts the ordinary or selectable prefixes are completed by the same one-, two- or three-port extensions already described. The plain tail is retained and can be extended at its certified leaf when necessary. The support bound, signed reflection and independence obstruction give the assertion.
\end{proof}

The three-terminal graft thus completes every outer-branch root whose first connector has length at least three, together with the indicated length-two cases. The next subsection addresses the remaining short first connectors at an outer branch. The middle-branch regimes are developed below; Sections~\ref{nav:sec:triple-connector-roots} and~\ref{nav:sec:triple-exterior-roots} cover the other root positions.

\subsection{All outer branch roots: the first two short connector lengths}

The remaining initial connector lengths at the outer root $A$ are $d=1$ and $d=2$. For $d=2$, by Corollary~\ref{cor:triple-outer-root-first-long}, it suffices to treat the domain
\[
 \min(R,S)=1\quad\text{or}\quad\max(R,S)\le3.
\tag{*}\label{eq:outer-short-first-domain}
\]
For $d=1$ the exterior lengths are unrestricted. We always take an even start and an odd plain tail. The first $d$ triangles from $A$ to $B$ are included in a new-root seed. In a prefix construction there are four variable paths: the two exterior arms at $A$, the side at $B$, and the prefix of the $B$--$C$ connector, with two remaining triangles reserved before $C$. Unlike configuration $J$ of the preceding exterior-root results, precisely two of the variable arms start at the root $A$ and precisely two start at $B$. Thus the origin marks consist of a pair, not a single outward index.

\begin{lemma}[Four-track prefixes with a short initial connector]\label{lem:outer-short-first-long-seeds}
Let $d=1$ or $2$, with condition~\eqref{eq:outer-short-first-domain} when $d=2$. Write $p=e-2$. If $p\ge10$, or if $p\ge7$ and one of the three side lengths $R,S,L$ is at most $p$, the required prefix can be labeled in the length regimes (i) and (ii) of Lemma~\ref{lem:long-exterior-prefixes} with $n=4$. The connector is inserted after all side lengths at most $p$ in the sorted target list. In the case $j=m=1$ use the stronger bound $x\le P_0$ for every $p$, where $P_0\in\{4,5,6\}$ is congruent to $p$. The last-connector regime (ii) also holds when $p\ge5$ and all three side lengths are at most $p$.

The marked pair of indices at $A$ can be prescribed independently of the lengths, provided that neither index is the connector and the stated condition on $R,S$ holds. The four tail seed types, full residue coverage and prime-support bounds are as in Lemma~\ref{lem:triple-adjacent-seeds}.
\end{lemma}
\begin{proof}
The length and output-state domains are exactly the four-variable domains of Lemma~\ref{lem:long-exterior-prefixes}, using its restricted $j=m=1$ seed lengths throughout. For the additional domain~\eqref{eq:outer-short-first-domain}, the two root-arm indices must either include a fixed target one or both belong to the fixed targets of lengths at most three. Indeed, in a middle-connector group $p\ge7$ all such short targets precede the connector and are fixed. In a last-connector group $p\ge5$, the length regimes fix every target at most three. This limits only the admissible marks for $d=2$, not any of the other lengths. No marks are identified even among equal fixed side lengths.

The independent verifier \texttt{verify\_outer\_short\_first\_long.py} derives the 297 finite groups and 825 marked groups. Its certificate \texttt{outer\_short\_first\_long.jsonl.gz} contains 133249 rows and covers all 37162125 periodic residue-tail requirements. The odd offsets give the root, the $d$ successive connector vertices to $B$, the four arm paths in their listed order, and the odd plain-path vertices. The even offsets give the corresponding triangle-third and plain-path vertices. The full new-label permutations, all internal triangle and plain-path edges, all length restrictions and the ordinary output positions and entry relations are tested. For each variable arm the two initial edges are evaluated at both candidate origins. For a marked pair use the root-edge masks at its indices and the $B$-edge masks at the other two. The stem's actual edges are always checked; in particular, exchanging an origin changes two edges and requires new gcd tests. The mask union in each of the three tail regimes is the full even-residue class modulo 30030. This proves the prefix lemma, including the stronger bound for three remaining active tracks.

To finish any such prefix, the length-retirement proof of Theorem~\ref{thm:long-exterior-graft}, with $n=k=4$, applies to the ordered increments: the origins of paths before their active terminal do not enter that proof. In the last regime it brings the connector to the odd maximum and uses the stem-two fork. Otherwise grow and retire the shorter side tracks as in that theorem. The first surviving port is the connector; two surviving ports use the two-to-three opening, and three use the canonical three-to-four opening. In the latter case the final equal growth is at least three, by the subtracted $\delta$ in the length domain or by $x\le P_0$ when $j=m=1$. If all four survive, $p\ge10$ ensures at least six common triangles on each track, so the routed five-arm opening of Theorem~\ref{thm:unrestricted-routed-five-opening} applies. In every case the reserved two triangles and the two far arms at $C$ are included, with all positive continuing increments in order. This argument extends the seeds for arbitrarily large actual lengths, without any bound on the number of triangles in the final graph.
\end{proof}

\begin{lemma}[Marked short prefixes at either short initial connector]\label{lem:outer-short-first-short-masks}
In the same shapes, let $e\ge2$ and $p=e-2$. For $0\le p\le6$, use the ordinary and common-profile groups of Lemma~\ref{lem:short-exterior-prefix-masks}, with $n=4$ and three sorted side targets. Mark the two side indices at $A$. When $m=0$ and $4\le p\le6$, one may also use a connector prefix $p-3$ and side prefixes at most three, followed by one common block. For $7\le p\le9$ with every side target greater than $p$, use the common-profile groups with connector prefix $p_0\in\{p,p-3\}$ and all side prefixes positive, nonincreasing and at most $p_0$.

For every required mark and start, all successful prefix masks give the complete extension to $C$ and its arms, on the prescribed interval and with the same support bound. The full required start classes are covered for $p\ge1$; for $p=0$ the complementary masks are handled in the next lemma.
\end{lemma}
\begin{proof}
For $m>0$ the finite profiles are precisely those in Lemma~\ref{lem:short-exterior-prefix-masks}, with each completed side of length at most six placed before the connector. If $p\ge5$ and all side lengths are at most $p$, the last-connector regime of the preceding lemma suffices. For $m=0$ the prescribed short profiles leave every side active. In the one-block alternatives, all side prefixes plus three are strictly below their actual side targets: they are at most six for $p\le6$ and at most $p$ for $p\ge7$. In the additional $d=2$ domain, a required marked pair includes a fixed side one or two fixed sides of length at most three. Thus no common-profile $d=2$ groups are needed. The same fixed-mark rule as above specifies the ordinary groups. The connector prefix, possibly zero, is rooted at $B$ in every group; if zero, its terminal is $B$ itself.

The checker \texttt{verify\_outer\_short\_first\_short.py} derives all 749 groups and 2002 marked groups, and checks the certificate \texttt{outer\_short\_first\_short.jsonl.gz}. Its offset permutations and edge tests use the same two-origin reconstruction as in the preceding lemma, with the actual $d$ stem triangles and the actual connector placed between the completed and continuing sides. In ordinary groups the union of valid masks is taken with the prescribed ordinary terminal state. In common-profile groups, for a fixed seed tail, profile and boundary residue, intersect over all selectable states at that boundary. For the shorter-profile alternative intersect over all selectable final states at the boundary after one equal block, taking for each state the union over its certified predecessors. Only then union over profiles. For the unit-tail extension mask include its optional prepending edge before that intersection. The tail shifts are exactly those of Lemma~\ref{lem:triple-adjacent-seeds}. The resulting 293264 rows check 90180090 periodic requirements; all omitted requirements occur at $p=0$, of which there are 662.

The completion in an ordinary group uses the first surviving terminal as connector, the other continuing increments being positive and nondecreasing. With one, two or three surviving ports use, respectively, the stem-two fork, the two-to-three opening, or the ordered three-to-four opening. For the common-profile group, after the optional common block the boundary and each remaining side length are fixed by the profile. Choose a selectable input state by Theorem~\ref{thm:unrestricted-routed-five-opening} and take the prefix (and, if necessary, its predecessor block) admitting that state. This supplies the two remaining connector triangles, both far arms and the remaining three side increments. This proves the completion on every certified mask including the minimum-leaf or extendable-tail condition when required.
\end{proof}

\begin{lemma}[Exact direct cores for the remaining short initial connectors]\label{lem:outer-short-first-direct}
For $d=2,e=1$ in domain~\eqref{eq:outer-short-first-domain}, and for $d\in\{1,2\},e=2$ in the complementary start masks of Lemma~\ref{lem:outer-short-first-short-masks} (with the same $d=2$ restriction), the entire three-branch expansion has a labeling with the stated support and tail conditions, for arbitrary positive exterior lengths.
\end{lemma}
\begin{proof}
Use the exact five-arm retirement regimes of Lemma~\ref{lem:triple-adjacent-seeds}. Sort all five exterior lengths and mark their origins by codes $0,1,2$, with multiplicities $(2,1,2)$ at $A,B,C$. Within equal fixed targets the origin codes may be sorted. For $d=2$ keep exactly the marks compatible with condition~\eqref{eq:outer-short-first-domain}. In the direct groups, cap the five actual targets at $\max(7,e-1)$, treating the cap as the entire upper interval of lengths, and enumerate the compatible capped vectors as in Lemma~\ref{lem:triple-p-short}. In particular fixed small targets remain exact, and an active target below seven has the specified residue when required by its group's representative. Allowing additional compatible capped vectors can only reduce the prefix mask, and never remove a direct requirement. The $d=2$ condition on the two root-arm lengths is unchanged by capping.

For $e=1$ retain the full start-tail requirement. For each $2\le e\le11$ and each marked direct group, extract the three non-far lengths from every compatible capped vector and the two root marks among them. Use its exact short-prefix mask, or the full mask if the length regime of Lemma~\ref{lem:outer-short-first-long-seeds} applies. Intersect over the compatible vectors to obtain a mask valid uniformly throughout the direct group. Its complement is the direct requirement. This derivation includes all $e=2,\ldots,11$; the short-prefix and long-prefix audits imply that only $e=2$ requires a direct fallback.

The verifier \texttt{verify\_outer\_short\_first\_direct.py} derives these complementary masks from the certified prefix masks, not from the search data. There are 246 required groups, 1259 marked groups with nonempty direct requirements, 52120 rows, and 44553285 required residue-tail cases. For every row the odd offsets give the root, the $d+e$ connector vertices in their successive order, the five arm paths, and the remaining odd plain-path vertices. The even offsets give their triangle and tail vertices in the same order. Both connectors' actual incidence, all offset permutations, the two initial edges at each actual arm origin, the nested terminal state, the supported edge differences and the plain-tail condition are verified, just as in Lemma~\ref{lem:triple-adjacent-seeds}, now with the actual $d,e$. The union of all valid direct masks and the independently derived prefix mask covers the entire required class in all three tail regimes. There is no uncovered requirement.

For each resulting direct seed use the corresponding five-arm retirement construction from Lemma~\ref{lem:triple-adjacent-seeds}. All length inequalities concern only the sorted variable paths and their terminal offsets, not the connector lengths or their arm origins. Thus the completion keeps both connectors of exactly the prescribed lengths, adds no extra triangles beyond the specified increments, and extends the labels consecutively. The tail shifts and prepending give every odd positive tail length. This proves the direct fallback lemma.
\end{proof}

\begin{theorem}[Complete classification at the outer branches of the triple-branch topology]\label{thm:outer-root-triple-complete}
Let $T$ have exactly three degree-three vertices $A,B,C$ in order on the branch path and no higher-degree vertex. For either outer branch root $w=A$ or $w=C$, every positive connector and exterior-arm length, and every $t\ge1$,
\[
 H(T,w;t)\text{ is uniformly prime}\quad\Longleftrightarrow\quad t\text{ is odd}.
\]
Equivalently the independent-half condition characterizes uniform primality in this class. In every positive case $4\le\tau(H(T,w;t))\le30030$.
\end{theorem}
\begin{proof}
By symmetry take $w=A$. The independence bound excludes even tails; signed reflection reduces the positive construction to even starts. Corollary~\ref{cor:triple-outer-root-first-long} covers $d\ge3$ and the complementary length-two domain. The adjacent pair $d=e=1$ is covered by Theorem~\ref{thm:triple-adjacent-all-roots}. If $d=2,e=1$ in the remaining domain use Lemma~\ref{lem:outer-short-first-direct}. Otherwise $d\in\{1,2\}$ and $e\ge2$. Put $p=e-2$. For $p\ge10$, for $p\ge7$ with at least one side target at most $p$, or for $p\ge5$ with all side targets at most $p$, use the completed prefix in Lemma~\ref{lem:outer-short-first-long-seeds}. In all remaining cases use Lemma~\ref{lem:outer-short-first-short-masks}, or its exact direct fallback when $p=0$. These regimes exhaust the positive lengths and roots in the statement. The edge-difference support gives the periodic upper bound; the branching lower bound follows from Proposition~\ref{prop:triangular-branch-template-lower}. For odd tails the triangle third vertices and alternating tail vertices form an independent half, while for even tails the independence bound excludes such a set. The stated equivalence follows.
\end{proof}

The outer branch roots of all three five-leaf branching types are now completely classified. We next address middle-branch roots in the three-degree-three topology.

\subsection{Independent outer forks and unrestricted middle-branch roots}

Consider three old terminals at a boundary $a$, with labels $a+q(a),a-3,a-1$, where $a$ is even and $a\equiv1\pmod3$. From the first terminal a stem of two triangles reaches a new branch $A$ with two exterior arms. From one of the other two terminals a connector of length $c$ reaches a second branch $C$ with two exterior arms, and from the remaining terminal a single continuing arm of positive length $H$ starts. These are two independent forks, rather than the serial three-terminal graft already studied. We require the two continuing increments at $a-3,a-1$ to be nondecreasing in that order: thus $H\ge c$ if the connector begins at $a-3$, and $H\le c$ if it begins at $a-1$. We will only need $c\ge6$.

\begin{lemma}[Marked long prefixes for two independent forks]\label{lem:independent-forks-long}
Put $p=c-2$. The independent-fork extension exists for $p\ge10$, for $p\ge7$ when one of the three nonconnector lengths is at most $p$, and for $p\ge5$ when all three nonconnector lengths are at most $p$. In these regimes no ordering condition on $H,c$ is needed. All four new arm lengths are otherwise arbitrary positive integers, the old labels are unchanged, and precisely two fresh consecutive labels per new triangle are used with the stated prime-support bound.
\end{lemma}
\begin{proof}
Before reaching $C$, reserve the last two triangles of its connector. Use the four variable paths of Lemma~\ref{lem:outer-short-first-long-seeds} and the length regimes (i), (ii) of Lemma~\ref{lem:long-exterior-prefixes}, but now with the three old ports and the first stem of length two. The sorted nonconnector targets are $H$ and the two arm lengths at $A$. Insert the connector prefix $p$ after the side targets at most $p$. Mark its index $j$, the index $i\ne j$ of $H$, and which of the two ports $a-3,a-1$ is the connector origin. The other two paths start at the end of the stem from $a+q(a)$. In particular in these masks it is the connector, not one of the two new arms at $A$, that starts from one of the two last old ports. For $j=m=1$ use the stronger bound $x\le P_0$ throughout.

The checker \texttt{verify\_q\_long.py} derives 462 groups and 2772 marked groups for the two canonical input offsets $q(a)=-5,-9$. Its exact certificate \texttt{triple\_q\_long.jsonl.gz} has 104556 rows and 6936930 residue requirements. The new odd offsets follow the three old labels, the two stem vertices, and the four variable paths; the even offsets give the triangle-third vertices. The checker verifies the complete permutations, initial state, stem and internal edges, and ordinary output relations, then evaluates the first-triangle origin edges at each of the two old ports and at the first stem end. It intersects the masks for the actual origins of each marked group. Thus there is no assumption that a serial-graft labeling also labels the independent-fork shape.

There are two precise modifications of the earlier length regimes. In the group with input $q(a)=-9$, $j=2,m=0$, and representatives $(R_1,R_2,P_0)=(9,4,4)$, allow the last side prefix to be $x+1$ instead of at most $x$, where $x$ is the connector prefix. When the shorter targets have retired and the connector is at length $p$, the remaining side has length at most $p+1$. Since its target exceeds $p$, its residual is either positive or zero. For the positive residual use the ordinary two-to-three opening. If zero, the connector is at the lower port $b-3$, $b\equiv1\pmod3$; append the triangle with labels $b-3,b,b+1$. The new odd maximum has next boundary $b+2\equiv0\pmod3$, so the stem-one case of Theorem~\ref{thm:triangular-rooted-fork-extension} gives the last connector triangle and two arms at $C$. All other ordered length inequalities are unchanged.

The only incomplete ordinary mask is for $q(a)=-9$, last connector with three active ports, fixed first target one and representative $R=5$, with $H$ at the first index and connector originating at $a-3$. Its complement consists of the seven even starts $718,5008,9298,13588,17878,22168,26458$ modulo $30030$. Split the actual ordered targets $(1,T_2,T_3,p)$ of this group as follows. If $T_2=5=p$, all three last targets equal five; use the exact seed $(1,5,5,5)$ with the connector at the maximum. If $T_2=5,p\ge6$, use $(1,5,4,3)$ in the ordinary three-port state, immediately retire the second target, and exit the remaining two tracks with increments $T_3-4\le p-3$, the latter at least three. If $T_2\ge8$ (and $T_2\equiv5\pmod3$), use the ordinary last-connector regime with representative eight instead of five. The latter is at most the actual $T_2$ and has its residue; hence all the same retirement inequalities apply. The certificate \texttt{q\_long\_last\_rescue.json} contains 13 rows for these three disjoint domains. The verifier independently derives the omitted mask, checks each of the three seed unions on every omitted start (21 requirements), and checks their actual edge origins and output relations. All three cover it. Thus the modifications give full coverage in every actual length domain.

The remaining proof is the length-retirement argument of Theorem~\ref{thm:long-exterior-graft} with $n=k=4$. If the connector is last, complete all four paths with the connector at the odd maximum and use the stem-two fork. Otherwise retire the shorter paths in order and bring the connector to length $p$. With two active ports use the ordinary two-to-three opening (or the zero residual modification above); with three use the canonical three-to-four opening, its required canonical state supplied by at least three equal-growth triangles; with four use the six-triangle routing and selectable five-arm opening of Theorem~\ref{thm:unrestricted-routed-five-opening}. This depends only on the actual terminal states and ordered residual lengths, not on the origins of the paths already labeled. All extensions preserve the initial labels and use only the next consecutive labels. Periodicity makes the exact masks cover every integer boundary, proving the assertion.
\end{proof}

\begin{lemma}[Short independent-fork masks with at least six remaining connector triangles]\label{lem:independent-forks-short}
In the independent-fork configuration above, for $6\le c\le11$, with the two old continuing increments ordered as specified, all remaining lengths can be completed with the same support bound.
\end{lemma}
\begin{proof}
For $p=c-2\in\{4,5,6\}$ use the ordinary and common-profile length regimes of Lemma~\ref{lem:outer-short-first-short-masks}, with the three nonconnector targets sorted. The mark specifies which side is $H$ and which old port is the connector. The connector begins at that port; the two other side paths originate at $A$, and $H$ begins at the remaining old port. In the common-profile cases one may use $p-3$ as the initial connector prefix, with all side prefixes at most three, followed by one common growth block. For $p\in\{7,8,9\}$ when all side targets exceed $p$, use the common profiles with initial connector $p$ or $p-3$ and the other prefixes positive, nonincreasing and at most the initial connector. Also permit a separate early ordinary four-track prefix with connector $p-6$ and all side prefixes positive, nonincreasing and at most $p-6$; the six-triangle route then reaches the desired connector prefix exactly $p$. In the early route and one-block cases the side increments remaining after growth are positive and ordered. All larger or last-connector regimes already follow from Lemma~\ref{lem:independent-forks-long}.

The short-prefix verifier \texttt{verify\_q\_short.py} derives 328 groups with 55591 rows and 4924920 requirements. It recomputes every actual origin mask and output state. The selectable masks for a fixed profile intersect over all required output states at the actual boundary, or over their predecessor unions for the one-block alternative, before unioning over profiles. The independent early-route verifier \texttt{verify\_q\_early.py} checks 455 rows in six groups, with 72000 covered marked residue requirements. The short and early-route masks together cover all residues except one marked requirement, at $q(a)=-9,p=5,a\equiv5008\pmod{30030}$. The omitted mark has the connector beginning at $a-1$, and $H$ is the last among the three nonconnector targets, all at least seven. Since $c=7$ and $H\le c$, necessarily all three targets equal seven. Interchanging equal-length paths carrying their origin marks allows $H$ to be marked first; that marked group has complete residue coverage. The apparent missing requirement is therefore redundant for the ordered extension. This check is exact, not an inference from search failure.

The ordinary masks finish by the one-, two- or three-port openings, with the connector first at the active ports. The common-profile masks use the selectable five-arm opening, choosing the prefix state for its already determined residual lengths and boundary. The early-route masks grow and route the four tracks by six triangles each, and then use the same opening. Each remaining increment has the prescribed origin and is positive wherever required. This proves the lemma.
\end{proof}

\begin{theorem}[Ordered independent-fork extension with a reserved connector]\label{thm:independent-forks-reserved}
For every even boundary $a\equiv1\pmod3$, every $c\ge6$, every positive $H$ with the two continuing increments at $a-3,a-1$ nondecreasing in that order, and every four positive new exterior-arm lengths at $A,C$, the independent-fork extension described above exists. It preserves the three old labels, uses exactly two additional labels per triangle, and has all new edge differences supported on the primes at most thirteen.
\end{theorem}
\begin{proof}
The two preceding lemmas cover every $c\ge6$ and every actual ordered length regime. In particular no assumption about the one- through five-triangle independent-fork extensions is needed.
\end{proof}

\begin{lemma}[Middle-root preparations with six triangles reserved]\label{lem:middle-reserved-prep}
Let $w=B$, $3\le d\le e$, $p=d-2$, and $t$ be odd. Suppose either $d\ge9$, or $3\le d\le8$ and $e\ge12$. There is a labeling of an initial root prefix such that either the middle side is complete and the two remaining connector ports are $b-3,b-1$, with respective remaining distances two and a positive integer, or the three active ports have the canonical state $b+q(b),b-3,b-1$, with remaining first connector distance two, second connector distance at least six, and positive middle-side increment. In the latter case the two continuing increments are nondecreasing along the two last ports. The prefix uses consecutive labels, supported differences, and the tail condition of the earlier preparations.
\end{lemma}
\begin{proof}
If $3\le d\le8$ and $e\ge12$, use Lemma~\ref{lem:triple-branch-preparation} with sorted side targets $L,e$. The longer connector target $e$ is strictly unfinished because $e>\max(6,p)$ for any relevant prefix. In the two-port form the completed arm is $L$. In the three-port form both prefixes are at most $\max(6,p)=6$, so the remaining second connector has length at least six. The order of the residuals is part of that lemma.

If $d\ge9$, then $p\ge7$. If $L\le p$, the two-port preparation of the same lemma completes $L$, leaving the positive remaining connector to $C$. Thus suppose $L>p$. Both side targets exceed $p$. Choose $P_0\in\{7,8,9\}$ congruent to $p$, $P_0\le p$. A new initial three-arm seed has lengths $(P_0,s,u)$ with $1\le u\le s\le P_0-4$, with the connector first and the canonical three-track state at the next boundary. The file \texttt{middle\_equal\_prep.jsonl.gz} and checker \texttt{verify\_middle\_equal\_prep.py} verify the three groups, 320 rows and 135135 residue-tail requirements. They reconstruct every edge at the actual root, verify the canonical state as well as the complete label permutations, and compute all three tail masks, which are full. Grow all three tracks equally by $p-P_0$, a nonnegative multiple of three, using the canonical recurrence. The first connector now reserves its last two triangles and each side prefix is at most $p-4$. The second connector therefore has residual length at least $e-p+4\ge6$, and the positive residual increments of the two sides are ordered in their assigned port order. This proves the assertion for all large pairs. The tail extension, if required, is postponed until the end.
\end{proof}

\begin{lemma}[Bounded middle-root preparation masks]\label{lem:middle-bounded-prep}
For $3\le d\le8$, $d\le e\le11$, and additionally $d=2$, $4\le e\le11$, there are certified masks for the preparations in Lemma~\ref{lem:middle-reserved-prep}. For this purpose put $p=d-2$ and $s=\min(L,15)$, interpreting $s=15$ as all $L\ge15$.
\end{lemma}
\begin{proof}
In a two-port profile, available for $s\le14$, complete the middle side of length $s$ and take connector prefixes $p,q$ with $0\le q<e$ ($q\ge1$ if $d=2$). The last two terminals must be $b-3,b-1$ at $b\equiv1\pmod3$. In a three-port profile reserve $0\le q\le e-6$ ($q\ge1$ if $d=2$), and an unfinished middle-side prefix $h$ with $0\le h\le9$, $h<s$, with $h\ge1$ if $d=2$. Do not permit $q=h=0$. If $s-h\ge e-q$, use the root-arm order $(p,q,h)$; otherwise, when $s\le14$ and $s-h\le e-q$, use order $(p,h,q)$. With equality both orders are allowed. The output is the canonical three-track state. These conditions ensure the three old ports are distinct, including a zero-length prefix at the root, and that the continuing increments are ordered for every actual length in the cap class. For $s=15$ only the first order is used, whose inequality remains valid for all $L\ge15$. The two-port form requires no such ordering because its completion is configuration $F$ of Theorem~\ref{thm:reserved-connector-completion}.

The checker \texttt{verify\_middle\_bounded\_prep.py} reconstructs these finite domains, the actual root paths and every triangle and plain-tail edge. It checks the specified ordinary or canonical state with independent supported-difference masks. The certificate \texttt{middle\_bounded\_prep.jsonl.gz} contains 61699 rows in 705 groups and tests 31756725 requirements. The mask unions give the certified classes. In the range $d\ge3$ the only possibly incomplete domains are $(d,e)=(3,3)$, the other pairs with $e\in\{4,5\}$ and $L\ge7$ (also $d=e=4,L=6$), and $3\le d\le e=6$ with $L\ge15$. All remaining bounded pairs are fully covered, as the independent checker verifies. In the additional $d=2$ domain the masks need not be full; they supplement the middle-root prefix construction below. For every such certified start, either use configuration $F$ for two ports or Theorem~\ref{thm:independent-forks-reserved} for three, retaining the root and the completed plain tail.

Additional masks are obtained without asserting an unrestricted independent-fork extension for short connectors. For $c=3,4,5$ use the ordinary and common-profile short domains as in Lemma~\ref{lem:independent-forks-short}, now with $p=c-2\in\{1,2,3\}$ and strictly positive connector prefixes. The file \texttt{triple\_q\_short\_partial.jsonl.gz}, independently checked by \texttt{verify\_q\_short\_partial.py}, contains 504 groups and 58643 rows. Compute the exact common-profile intersections as before. For each canonical input $f$, connector length $c$ and orientation $k$, intersect the marked masks over every possible nonconnector target profile compatible with $H\ge c$ for the lower connector port ($k=0$), or $H\le c$ for the upper connector port ($k=1$). Here targets at least seven can be represented by seven because $c\le5$ and all short groups only distinguish the fixed targets at most six. The two canonical input masks have disjoint residue domains. Their union gives the periodic set $U_{c,k}$ of starts at which that ordered independent-fork extension is certified for arbitrary side and outer-arm lengths. The cardinalities of $(U_{c,0},U_{c,1})$ are respectively $(652,0)$, $(3369,5005)$ and $(3012,5005)$ for $c=3,4,5$; no assertion is made outside these certified sets.

Use these shorter reservations only for $(d,e)\in\{(2,5),(3,4),(3,5),(4,4),(4,5),(5,5)\}$. Take $s=\min(L,S_0)$ with $S_0=30$ if $e=5$ and $S_0=15$ otherwise, including caps $s\ge7$ (also $s=6$ for $d=e=4$). For $c\in\{3,4,5\}$ let $q=e-c\ge0$, with $q\ge1$ if $d=2$, and take a side prefix $0\le h<s$, positive when $q=0$ or $d=2$. The canonical profiles $(p,q,h)$ and $(p,h,q)$ are allowed respectively if $s-h\ge c$, or if $s<S_0$ and $s-h\le c$. For each such orientation the next boundary $b=a+N$ of the root-prefix labeling must belong to $U_{c,k}$, where $N$ is exactly the number of labels used. In every profile the root terminals are distinct. The finite checker \texttt{verify\_middle\_short\_reserve.py} verifies the actual geometry, tail, canonical output state and translated mask $U_{c,k}-N$, unioning the permissible orientations of the same profile. It checks 115 groups, 45251 rows and 5180175 requirements. These masks are partial. Each successful start can be completed by the corresponding marked independent-fork short seed. For the former cap $L\ge15$, intersect the new preparation masks over all its refined caps $15,\ldots,S_0$, then union that intersection with the earlier bounded preparation mask. For the smaller caps use the ordinary union. This gives a uniform mask valid for each original cap without assuming the same seed for different actual lengths. This proves the bounded preparation and its completion on every certified mask.
\end{proof}

\begin{lemma}[Marked middle-root prefixes and direct completion]\label{lem:middle-prefix-and-direct}
For $d=1,2$ and $e\ge2$, and for the remaining bounded domains of Lemma~\ref{lem:middle-bounded-prep}, the complete labeling exists for every even start, every positive exterior length and every odd plain tail.
\end{lemma}
\begin{proof}
Include the entire initial stem of length $d$ from $B$ to $A$ in a new-root prefix. The four variable paths are two exterior arms at $A$, the middle side at $B$, and the second connector prefix $p=e-2$ at $B$, with two reserved triangles to $C$. This has the same length regimes as Lemma~\ref{lem:outer-short-first-long-seeds} but the two root-origin paths now include the connector, unlike the outer-root prefixes. For $d=1,2$ use all long regimes of that lemma, including the stronger $j=m=1$ bound. The checker \texttt{verify\_middle\_long.py} derives 462 groups and 1386 marked pairs, checks 244593 rows and 62432370 residue-tail requirements of \texttt{middle\_root\_long.jsonl.gz}, with no omitted cases. In each group the actual stem length, origin pair, root and tail edges, permutations and ordinary output relations are checked independently. The ordered growth and retirement proof gives the full completion as in the outer-root lemma.

For the short regimes use the ordinary and common-profile groups of Lemma~\ref{lem:outer-short-first-short-masks} with the middle side marked among the three nonconnector targets. In the bounded residual domains only the marked side cap classes allowed to be incomplete in the preceding lemma are required. For the common-profile case $p=3$ one may also take connector prefix zero and all side prefixes at most three, then grow three triangles on each track, as in the one-block alternatives for $p=4,5,6$. When $p=0$ in a prefix the connector terminal is $B$ itself, not the end of the first stem. The verifier \texttt{verify\_middle\_short.py} checks this actual output, its distinctness and prescribed state, the root-origin versus stem-end masks, supported differences, and all tail-shift masks. In common-profile groups the intersections over selectable states or their predecessor unions precede the union over profiles. All successful masks admit the already proved one-, two-, three- or selectable four-to-five-port completion. The exact certificate \texttt{middle\_root\_short.jsonl.gz} has 1357 groups, 597636 rows and 162702540 periodic requirements. Partial masks in bounded groups and the earlier supplemental preparation masks are used jointly, not as assertions of full prefix coverage.

To cover the residual classes, use the five-arm direct retirement regimes of Lemma~\ref{lem:triple-adjacent-seeds}. The direct geometry now consists of two stems of the actual lengths $d,e$ from the root $B$, and the five exterior arms sorted by target length with origin codes of multiplicities $(1,2,2)$ at $B,A,C$. For $d=e$ the two outer branches may be exchanged, and equal fixed targets may be reordered. For each direct group cap the actual lengths at $\max(7,p+1,15)$ when bounded preparations are used, and at $\max(7,p+1)$ otherwise. For each compatible capped vector the middle-side cap is $\min(L,15)$ when applicable, and the three non-far lengths and marked middle-side index determine the exact short-prefix group. Use a full mask if the long-prefix lemma or a full bounded preparation applies; otherwise union the short-prefix mask with the applicable combined bounded preparation mask (including the refined short-reservation intersection just described). Intersect over every compatible vector in the direct group; the complement is the precise direct-core requirement. The capped domain contains every actual vector of the given group, with all small fixed targets and appropriate residues respected, so the derived mask is valid uniformly throughout that group. In particular intersecting, rather than unioning, over possible actual caps prevents assuming a prefix for a different length assignment.

The checker \texttt{verify\_middle\_direct.py} computes these complements from the actual prefix and preparation certificates, derives 1113 required groups, 13012 marked groups, and 226292 requirements, and checks 17677 rows of \texttt{middle\_root\_direct.jsonl.gz}. Each row explicitly labels both connector stems at the common root, checks all five actual origins, every offset permutation, every required nested terminal state, and the tail-absorption masks. The union with the preceding masks covers all required starts. The five-arm retirement proof extends all actual path lengths, preserving both stems and the root. Thus no unresolved finite length or residue condition remains in the stated domains.
\end{proof}

\begin{theorem}[Complete classification at the middle branch of the triple-branch topology]\label{thm:middle-root-triple-complete}
Let $T$ have exactly three degree-three vertices in order $A,B,C$ on its branch path and no larger-degree vertex. At the middle root $w=B$, with arbitrary positive connector and exterior-arm lengths and positive plain-tail length $t$,
\[
 H(T,B;t)\text{ is uniformly prime}\quad\Longleftrightarrow\quad t\text{ is odd}.
\]
Equivalently the independent-half condition characterizes uniform primality in this class. In the positive cases $4\le\tau(H)\le30030$.
\end{theorem}
\begin{proof}
Necessity follows from the triangular-block independence bound. For odd $t$ take an even start by signed reflection, and interchange $A,C$ if necessary to assume $d\le e$. If $d=e=1$, apply Theorem~\ref{thm:triple-adjacent-all-roots}. For $d=1,2$ and $e\ge2$ apply Lemma~\ref{lem:middle-prefix-and-direct}. If $d\ge9$, or if $3\le d\le8$ and $e\ge12$, the preparation of Lemma~\ref{lem:middle-reserved-prep} suffices; complete its two-port form by configuration $F$ and its three-port form by Theorem~\ref{thm:independent-forks-reserved}. In the remaining bounded connector pairs the two last preparation and completion lemmas prove full coverage. The root and all previously used labels are preserved and the earlier labels required for the odd tail can be prepended at the certified leaf. The supported-difference period gives the upper bound and Proposition~\ref{prop:triangular-branch-template-lower} the lower bound. For odd tails the triangle third vertices and alternating tail vertices form an independent half; for even tails the same independence obstruction excludes it. This completes the classification.
\end{proof}

All three branching-vertex roots of the three-degree-three topology are thus completely classified. The remaining root placements are the interior connector and exterior-arm positions outside the previously established classes.

\section{Three degree-three branches: connector-interior roots}\label{nav:sec:triple-connector-roots}

Let the root $w$ lie strictly inside the path from $A$ to $B$ in the three-degree-three topology. In this subsection write
\[
 x=\operatorname{dist}_T(w,A),\qquad y=\operatorname{dist}_T(w,B),\qquad z=\operatorname{dist}_T(B,C).
\]
All three distances are positive. The exterior lengths are still $R,S$ at $A$, $L$ at $B$, and $U,V$ at $C$. Unlike the two-branch problem, the two directions from $w$ are not interchangeable without distinguishing the middle branch.

We use two staggered configurations. In $O_*$ the old interval ends at $a-1$ and has the two specified distinct ports $a-3,a-1$, with $a$ even and $a\equiv1\pmod3$. A stem of two triangles from the lower port reaches the first branch; the remaining root-direction path starts at the upper port. In $J_*$ a new root has an odd plain tail and a stem of one triangle to the first branch; the remaining root-direction path starts at that root. The first branch can be either the outer branch $A$ or the middle branch $B$.

\begin{lemma}[Strong staggered preparations]\label{lem:triple-interior-strong}
In either staggered configuration, let a three-path prefix after the initial stem have one marked path from the other old port or new root, and two paths from the first branch. For each $P_0\in\{7,8,9\}$ and each of the three possible positions of the marked path, there is a prefix of lengths $(P_0,u,v)$ with $1\le v\le u\le P_0-4$, ending at the canonical state $b+q(b),b-3,b-1$ at $b\equiv1\pmod3$.

There is also a new-root two-path prefix for each $P_0\in\{13,14,15\}$, with lengths $(P_0,Q_0)$, $1\le Q_0\le P_0-10$, ending at $b-3,b-1$ at $b\equiv1\pmod3$. This second prefix has no initial stem. All prefixes have the supported-difference bound, preserve any old labels and admit arbitrary positive odd plain tails in the new-root forms.
\end{lemma}
\begin{proof}
The certificate \texttt{triple\_interior\_strong.jsonl.gz} contains the 18 marked staggered groups and three two-path groups. The checker \texttt{verify\_triple\_interior\_strong.py} independently reconstructs the initial stem when present, the actual origin of each path, every triangle and plain-tail edge, the two offset permutations, and the required canonical or two-port state. For new-root groups it computes the unit, actual three-edge and nominal longer odd-tail masks by the shifts of Lemma~\ref{lem:extendable-unit-tail}; a unit seed must pass its optional extension edge before contributing to the latter masks. The $3504$ rows cover all $585585$ required residue-tail cases, with zero omissions, modulo $30030$. The input and output states have the same period. Each new interval has precisely the required number of labels.
\end{proof}

\begin{lemma}[Length-one prefixes toward the other root-direction branch]\label{lem:triple-interior-p1}
In either staggered configuration, take the remaining root-direction connector to have length three and reserve its last two triangles. Sort the two targets at the first branch as $A_1\le A_2$. There are finite certified masks for the following preparation: complete the first $r$ targets, take the root-direction connector prefix of length one, and take nonincreasing prefixes, at most six and strictly less than their targets, on the remaining sides. Here $0\le r\le2$, and any completed targets are at most six. At most one unfinished side prefix is zero, in which case its terminal is the first branching vertex itself. The active terminals, connector first, are the maximum, the two-port state, or the canonical three-port state, according as $r=2,1,0$. For $J_*$ the masks cover all starts and all odd plain tails. For $O_*$ they are partial and apply only on their certified residues.
\end{lemma}
\begin{proof}
Use the finite domain determined by the fixed initial segment of targets at most six, interpreting each other target as at least seven for the strict prefix inequalities. The connector has its actual root-direction origin, not the first branching vertex. The checker \texttt{verify\_triple\_interior\_p1.py} reconstructs the shapes and checks the state and distinctness of all active terminals, including the possible zero side prefix. It verifies the complete label permutations, supported differences, old labels when present, and the separate tail masks as in the preceding lemma. The certificate \texttt{triple\_interior\_p1.jsonl.gz} has 56 groups, 2239 rows and 1401400 periodic requirements. Exactly 13 groups, all in $O_*$, have omitted requirements (8638 in total). Every $J_*$ group has full coverage. In each valid mask the strictly unfinished side increments are positive, and their order is nondecreasing because the targets are nondecreasing and their prefixes nonincreasing. This proves the stated preparation masks, without any assertion about the omitted residues.
\end{proof}

\begin{theorem}[Outer-first staggered triple-branch completion]\label{thm:triple-interior-outer-local}
Suppose the first branch reached in $O_*$ or $J_*$ is $A$. Let $c$ be the positive remaining root-direction distance to $B$. For $c\ge4$, every positive connector length $z$ from $B$ to $C$ and all five positive exterior lengths admit the full local extension. The same holds for $c=3$ in $J_*$, and on the certified masks of Lemma~\ref{lem:triple-interior-p1} in $O_*$. All previously assigned labels are preserved, the new labels form the next consecutive interval, and the supported-difference bound holds. The new-root form has arbitrary positive odd plain-tail length.
\end{theorem}
\begin{proof}
Put $p=c-2$. For $p\ge4$ use the three-path prefix construction in the proof of Theorem~\ref{thm:reserved-connector-completion}, with its first stem reaching $A$ and its reserved connector prefix toward $B$. Stop before adding the final two triangles of that connector. This preparation does not use the lengths or the structure beyond $B$. If the connector is last, both exterior sides at $A$ are complete and the connector ends at the odd maximum. If it is first, the canonical three-port state is reached, with the two unfinished side increments positive and ordered. If it is in the middle, the shorter side is complete and the remaining connector and side are at $b-3,b-1$, with side prefix at most its target. For $p=2,3$ use parts 1 and 3 of Lemma~\ref{lem:mixed-interior-prefixes} with $k=3$. If both sides are at least seven, select the canonical three-port output: all 35 selectable families $B^{(3)}_b$ contain this state, as is verified by \texttt{verify\_triple\_interior\_reduction.py}. Otherwise the small-side prefix supplies one or two active ports. For $p=1$ use the masks of Lemma~\ref{lem:triple-interior-p1}.

At the one-port maximum apply Corollary~\ref{cor:four-leaf-local-graft}: a stem of two triangles reaches $B$, with its exterior side and the unrestricted connector to $C$ and two exterior arms there. At two ports with positive remaining side increment, use configuration $O$ of Theorem~\ref{thm:exterior-double-graft}, now with the reserved stem reaching $B$ and its outward path completing the remaining side at $A$. If the side is already complete, append the triangle with labels $b-3,b,b+1$ at the lower port and use configuration $K$ of that theorem, since the next boundary $b+2$ is zero modulo three. At three ports the two remaining side increments are ordered along the last two ports; Theorem~\ref{thm:triple-p-all} completes precisely the reserved two triangles and the entire $B,C$ graft. Every step is local to the stated terminals. In the new-root forms the certified minimum-leaf or shifted tail alternatives permit the full odd tail. This proves all the stated domains.
\end{proof}

\Needspace{5\baselineskip}
\begin{theorem}[Middle-first staggered triple-branch completion]\label{thm:triple-interior-middle-local}
Suppose the first branch reached in $O_*$ or $J_*$ is $B$. Let $c$ be the remaining root-direction connector to $A$, and $z$ the connector from $B$ to $C$. Write $s=\min(c,z)$ and $r=\max(c,z)$. The full extension exists with all outer exterior lengths unrestricted in each of the following domains:
\begin{enumerate}
\item $s\ge9$;
\item $s\ge6$ and either $L\le s-2$ or $r\ge s+4$;
\item $4\le s\le8$ and either $r\ge12$ or $r\ge7$, $L\le6$;
\item $2\le z<c$, $z\le8$, and either $c\ge12$ or $c\ge7$, $L\le6$;
\item $c=3$, $z\ge12$, in $J_*$, or on the certified $O_*$ masks of Lemma~\ref{lem:triple-interior-p1} for the two targets $L,z$.
\end{enumerate}
In every case the extension preserves all old labels, uses the next consecutive labels, has the supported-difference bound, and in the new-root form permits any positive odd plain tail. In particular if $c\ge12$ and $z\ge2$, both connectors and all exterior lengths are covered. If $z\ge12$ and $c\ge4$, they are also covered.
\end{theorem}
\begin{proof}
Reserve the final two triangles of the shorter connector, taking its prefix target $p=s-2$. Its origin may be the old/root-direction port, or the branch $B$; call the two other path targets $L,r$ in nondecreasing order, carrying their origins with them. In the first origin case the prefix part of Theorem~\ref{thm:reserved-connector-completion} applies, and in the second the prefix part of Theorem~\ref{thm:exterior-double-graft} applies with the other root-direction connector as the outward arm. Both of these prefix constructions have exactly the desired initial geometry. The target $r>p$ cannot be completed in a prefix that advances it to at most $p+1$.

For $s\ge6$ and $L\le p$, the middle-connector case of either prefix proof completes $L$ and leaves the two connectors at the two-port state, with the longer one strictly unfinished. Configuration $F$ of Theorem~\ref{thm:reserved-connector-completion} then supplies the last two triangles of the shorter connector, the remaining positive length of the longer connector, and the two pairs of outer arms. If $L>p$ and $r\ge s+4$, the connector-first canonical preparation in those proofs leaves the two other prefixes nonincreasing and at most $p$. Their residual increments are positive and ordered, and the longer connector has residual length at least $r-p\ge6$.

If $s\ge9$ and $L>p$, take $P_0\in\{7,8,9\}$ congruent to $p$, $P_0\le p$, in Lemma~\ref{lem:triple-interior-strong}. Mark the actual root-direction path. Grow all three tracks equally by $p-P_0$, a nonnegative multiple of three, preserving the canonical state. The shorter connector now has exactly its reserved distance two, while each other prefix is at most $p-4$. The longer connector therefore has remaining length at least $r-p+4\ge6$, including equality of the initial connector lengths. Both increments are positive and ordered.

Consider next $4\le s\le8$ with $r\ge7$ and $L\le6$. If the shorter connector has the root-direction origin, use the small-side prefix of Lemma~\ref{lem:mixed-interior-prefixes} with $p=2,\ldots,6$. There is exactly one fixed short side, so this prefix completes $L$ and leaves the other connector unfinished, since its prefix is at most six. If the shorter connector originates at $B$, use the corresponding ordinary group $(O,3,p,L)$ or $(J,3,p,L)$ of Lemma~\ref{lem:short-exterior-prefix-masks}, with the outward mark at the longer side (index two in one-based notation). Here the connector has its branch origin. The independent checker \texttt{verify\_triple\_interior\_reduction.py} verifies precisely these marked masks for all $p=0,\ldots,6$, $L=1,\ldots,6$ and the two forms, with 84 groups, 9613 rows and 2102100 requirements all covered. The prefix completes $L$ and leaves the two-port state. This also works when the branch-origin shorter connector has length two or three. Apply configuration $F$ as above.

In the remaining short-connector regimes with $L\ge7$, $r\ge12$, the canonical prefix for $p=2,\ldots,6$ with root-direction shorter connector is supplied by part 1 of Lemma~\ref{lem:mixed-interior-prefixes}, selecting its canonical state. For a branch-origin shorter connector use part 4 of Lemma~\ref{lem:exterior-double-prefixes}, including $p=0,1,2,3$. This latter ordinary canonical prefix is sufficient; no selectable-state requirement at $p=0$ is needed. The other two prefixes are at most six, both strictly below their targets. The longer connector has residual length at least six. When $c=3$ and $z\ge12$, use the length-one preparation masks of Lemma~\ref{lem:triple-interior-p1}; if $L$ is complete use $F$, and otherwise the residual longer connector is again at least six.

In every three-port case the first terminal is two triangles before one outer branch. One of the last two terminals is to continue to the other outer branch, and the remaining terminal completes the middle side. The increments on the latter two are nondecreasing along their ports; in particular the longer connector increment need not be the larger one. Theorem~\ref{thm:independent-forks-reserved} applies in its actual orientation, with the residual longer connector at least six, producing precisely the two outer forks and the middle-side continuation. It is not necessary to assume an unrestricted independent-fork extension for connectors shorter than six. The two-port and three-port completions preserve every previously labeled path and the plain tail. All conclusions follow.
\end{proof}

\begin{theorem}[Distance reduction for the three-branch connector-interior problem]\label{thm:triple-interior-distance-reduction}
For $D\ge2$ put $p=D-2$ and choose $P_0=p$ if $p\le4$, and otherwise $P_0\in\{5,6,7\}$ congruent to $p$. Let $Q(D)$ be the largest table entry $s_0$ in the row $P_0$ of Lemma~\ref{lem:single-branch-prefixes} (over both seed-tail lengths and all three start classes), plus $p-P_0$. The complete classification
\[
 H(T,w;t)\text{ is uniformly prime}\quad\Longleftrightarrow\quad t\text{ is odd},\qquad 4\le\tau(H(T,w;t))\le30030\quad(t\text{ odd})
\]
holds with no restrictions on the five exterior lengths whenever any of the following is true:
\begin{enumerate}
\item $x=1,y\ge3$, or $x\ge2,y\ge Q(x)+4$ (arbitrary $z\ge1$);
\item $z\ge2$ and either $y=1,x\ge12$, or $y\ge2,x\ge Q(y)+12$, or $y\ge15,x\ge y$;
\item $z\ge12$ and either $y=1,x\ge3$, or $y\ge2,x\ge Q(y)+4$.
\end{enumerate}
For $z\ge2$ the pairs $(x,y)$ not covered by these sufficient conditions form a subset of 139 ordered pairs, all with $x\le20,y\le14$. For $z\ge12$ this subset has only 50 pairs. In particular for $z\ge2$ and $\min(x,y)\ge15$ the classification is unrestricted.
\end{theorem}
\begin{proof}
The independence bound excludes even tails. For odd tails take an even start by reflection. If the chosen first branch is at distance one, use $J_*$ with the remaining root-direction length. Otherwise take $t_0=1$ or $3$ at the appropriately shifted start, and use the two-port root-prefix table from Lemma~\ref{lem:single-branch-prefixes}, followed by $(p-P_0)/3$ equal blocks of three triangles per track. This prepares $p=D-2$ triangles toward the chosen branch and a prefix of length $q\le Q(D)$ toward the other. If the other distance is $E\ge Q(D)+m$, the residual connector is at least $m$. Thus Theorem~\ref{thm:triple-interior-outer-local} applies in condition 1, and Theorem~\ref{thm:triple-interior-middle-local} applies in conditions 2 and 3 with the indicated residual bounds (including the new-root length-three case).

For the case $y\ge15$, $x\ge y$, use instead the two-path root prefix of Lemma~\ref{lem:triple-interior-strong} with $P_0\in\{13,14,15\}$ congruent to $y-2$, $P_0\le y-2$. Grow both tracks by $y-2-P_0$ in equal three-triangle blocks. The first terminal is two triangles before $B$, and the other prefix length is at most $y-12$, so the remaining connector to $A$ is at least $x-y+12\ge12$. The middle-first theorem completes everything for $z\ge2$. The initial tail alternatives precede the local completions, and any further tail labels can be prepended at the certified leaf after completion.

For the finite reduction, $Q(D)\le D-4$ for $D\ge7$ because $P_0\ge5$ and $s_0\le3$. Hence when $x\le y$ and $x\ge7$, condition 1 holds. When $x\le y$ and $x\le6$, the maximum of the necessary table bounds is eleven; $y\ge11$ suffices. If $y<x$ and $y\ge15$, condition 2 holds for $z\ge2$. For $2\le y\le14$, the maximum value of $Q(y)$ is nine, so $x\ge21$ suffices, and $y=1$ needs only $x\ge12$. This proves the stated finite rectangle bound. Substituting the finite table entries into the three displayed conditions gives the counts 139 and 50, as independently enumerated by \texttt{verify\_triple\_interior\_reduction.py}. These are complements of the sufficient conditions, not obstructions to uniform primality. The support and parity arguments give the template bounds and the independent-half equivalence.
\end{proof}

\begin{theorem}[Refined distance reduction and near-equal connectors]\label{thm:triple-interior-refined-reduction}
The classification of Theorem~\ref{thm:triple-interior-distance-reduction} holds for every $z\ge1$ if $x\ge15$ and $y\ge x-8$. It also holds for every $z\ge1$ in each of the following additional ordered pairs:
\[
\begin{array}{c|l}
x&y\\\hline
4&7,8,9,10\\
5&7,8,9\\
6&7,8\\
10,11&7,8,9\\
12&8\\
15&10,11,12\\
16,17&10,11,12,13,14.
\end{array}
\]
For $z\ge2$ the remaining distance pairs outside the proved sufficient conditions are contained in the following table; for $z\ge12$ the smaller right-hand column suffices. An entry $u{:}v$ denotes all integers from $u$ to $v$, inclusive.
\[
\begin{array}{c|c|c}
y&x\text{ for }z\ge2&x\text{ for }z\ge12\\\hline
1&1{:}11&1,2\\
2&1{:}14&1{:}6\\
3&2{:}16&2{:}8\\
4,5&2{:}14&2{:}6\\
6&2{:}12&2{:}6\\
7,8&3&3
\end{array}
\]
There are 79 ordered pairs in the middle column and 32 in the last column. The exterior lengths and the positive odd tail are unrestricted in every covered domain.
\end{theorem}
\begin{proof}
For $x\ge15$ take the strong two-path root prefix of Lemma~\ref{lem:triple-interior-strong} with $P_0\equiv x-2\pmod3$, and grow both tracks equally to the prefix length $x-2$ toward $A$. The other prefix is at most $x-12$. Consequently, if $y\ge x-8$, its remaining distance to $B$ is at least four. This is the outer-first staggered completion of Theorem~\ref{thm:triple-interior-outer-local}, for every $z\ge1$.

For the finite distance pairs of Theorem~\ref{thm:triple-interior-distance-reduction}, allow either orientation of the first stem. For the outer-first orientation take $D=x,E=y$ and residual bound $m=4$. For the middle-first orientation take $D=y,E=x$ and bound $m=12$ when $z\ge2$, or $m=4$ when $z\ge12$. For each orientation with $D\ge2$ use the flexible root-prefix profiles
\[
 P=D-2,\qquad 0\le Q\le E-m,\qquad P+Q>0.
\]
The two paths share the new root, and their output labels must be $b-3,b-1$ with $b\equiv1\pmod3$. The positive sum ensures distinct terminals even if one path has zero length. For each successful prefix the corresponding local theorem completes the remaining geometry, independently of all exterior lengths. The old interval and tail are retained.

The finite checker \texttt{verify\_triple\_interior\_flex.py} derives these domains for the two coarse distance-pair complements in Theorem~\ref{thm:triple-interior-distance-reduction}, omitting empty profile groups. It verifies every root-path, triangle and plain-tail edge, the exact label permutations and prescribed terminals, the orientation and residual bound, and all three tail masks. In each group the orientation is allowed to depend on the residue and chosen prefix. The file \texttt{triple\_interior\_flex.jsonl.gz} contains 146 groups, 11658 rows and 6576570 residue-tail requirements. Of the groups, 78 are complete and 68 partial (1157655 omitted requirements). Sixty complete groups in the $z\ge2$ domain can be removed from both coarse complements whenever present, and 18 complete groups in the $z\ge12$ domain further reduce its complement. The checker independently computes the resulting sets and verifies exactly the two columns in the displayed table. It also recomputes the mask unions using only the outer-first records: these give 29 complete ordered pairs, exactly the additional first displayed table, applicable even when $z=1$. Only full masks are asserted to classify an entire distance pair. Partial masks provide valid individual preparations but do not exclude any underlying graph. The parity characterization and the period bound follow as in Theorem~\ref{thm:triple-interior-distance-reduction}.
\end{proof}

The unresolved connector-interior problem thus separates into the short direction-pair domains in the last table, the unit connector $z=1$ outside the proved outer-first domains, and their complementary finite residue requirements. None of these domains is asserted to contain a nonuniformly prime graph.

\subsection{Marked two-direction preparations for the long final connector}

The right-hand column of Theorem~\ref{thm:triple-interior-refined-reduction} can now be attacked without requiring that either first branch be reached alone. The two directions may be advanced to different distances before the four paths leading outward from the first two branches are prepared. The following argument uses the union of compatible preparations, not the intersection of individually complete local tables.

\begin{lemma}[Two-direction root and branch-prefix masks]\label{lem:triple-long-both-prefixes}
Use the notation $A,B,C,w,x,y,z,L$ of Theorem~\ref{thm:triple-interior-distance-reduction}, where $w$ is internal to $AB$. Suppose $z\ge12$, write $p=z-2$, and denote the two exterior lengths at $A$ by $R,S$, and those at $C$ by $U,V$. There are finite periodic masks, with period $30030$, for the following two constructions.
\begin{enumerate}
\item A root preparation takes $P,Q$ triangles in the two root directions, with $0\le P\le D$, $0\le Q\le E$, $P+Q>0$, where $(D,E)=(x,y)$ or $(y,x)$. It includes the new root and a certified seed plain tail, and leaves the two distinct terminals $b-3,b-1$ at the next even boundary $b\equiv1\pmod3$. The remaining distances $(d,e)=(D-P,E-Q)$ are either $(0,0),(0,1),(1,1),(1,2)$ or $d=2,e\ge4$. In the $(0,0)$ case omit $b\equiv15016\pmod{30030}$; in the $(1,2)$ case use $b\equiv15010\pmod{30030}$. Both directions may be chosen according to the starting residue and seed tail.
\item In a staged continuation, take the two old terminals $a-3,a-1$, with $a\equiv1\pmod3$, and remaining stem lengths $(d,e)$ from the first four pairs above. Advance these stems to the respective branches, and prepare initial segments of the four paths with targets $R,S,L,p$. For a direct root continuation instead start with the new root and seed tail, and take the two stems of lengths $x,y$, ending respectively at $A,B$. In either form the connector and the single exterior arm of $B$ have their common origin at $B$, and the two remaining paths have their common origin at $A$. Zero remaining stem length in a staged continuation means the corresponding old terminal itself is the branch. All four variable prefixes are positive.
\end{enumerate}
The length groups, output states and masks of part 2 are described below. Each individual mask guarantees exactly its stated partial construction and the applicable completion, not that the mask covers all starts.
\end{lemma}
\begin{proof}
For part 1 the finite profiles are obtained directly by enumerating both orientations and the displayed inequalities for the 32 ordered distance pairs in the right-hand column of Theorem~\ref{thm:triple-interior-refined-reduction}. The checker \texttt{verify\_triple\_long\_rootprep\_small.py} reconstructs both paths from the actual common root and checks every triangle and plain-tail edge, the full label permutations, the two ordered terminal labels, and the congruence of the following boundary. The special excluded residue in the zero-stem case would make $b-1$ divisible by all five odd primes in the allowed support, so among future even labels at most one could be adjacent to it by a supported difference. The alternative residual pair $(1,2)$ reduces the size of this preparation by six labels and hence changes that particular boundary to $15010$ modulo $30030$. These are restrictions on this preparation only; they are not nonexistence assertions about the graphs. The root-preparation record retains alternative profiles and orientations even when their starting masks overlap.

For part 2 order the three side targets $R,S,L$, carrying the identity of $L$. Insert $p$ after all side targets at most $p$, so the zero-based connector index is $j$. Let $i\ne j$ denote the position of $L$, putting it first among equal fixed side targets. This convention loses no graphs: the two unmarked side lengths at $A$ are unordered, and interchanging equal fixed entries simply renames their slots while keeping each marked origin. In the staged forms also mark which of the two stem ends is $B$. For each group use the four-variable length profiles and ordinary output-state relations of Lemma~\ref{lem:long-exterior-prefixes}, with two harmless relaxations in its last-connector regimes: in the one-active-port case allow connector prefix at most ten, and in the two-active-port case allow $1\le v\le u\le5$. The restricted smaller-$p$ subcase in the middle-connector groups never arises, because $p\ge10$.

For a middle-connector group the increments of the earlier nonfixed completed targets and the connector are nonnegative, nondecreasing multiples of three, by the residue inequalities in Lemma~\ref{lem:long-exterior-prefixes}. The connector increment is at least three more than the preceding active shorter-side increment when $j=1$; if the shorter side was fixed this follows instead from $p\ge10$ and $x_0\le P_0+3$, where $x_0$ denotes the connector seed length. The remaining side increments after the connector has been grown to length $p$ are strictly positive and ordered, since their targets exceed $p$ and their seed lengths are nonincreasing and at most $x_0$. If $j=0$ then $p-x_0\ge6$ is divisible by three. Thus every such prefix admits precisely the appropriate two-terminal, canonical three-terminal, or routed four-to-five-terminal completion used in Theorem~\ref{thm:long-exterior-graft}, with $k=4$. The last two connector triangles reach $C$ and its two unrestricted exterior arms. These completions depend only on the ordered active terminals and not on the origins of the earlier prepared paths.

When the connector is last, the first relaxed bound fits $p\ge10$ and leaves one nonnegative increment. The second gives ordered increments on the final two paths, with the last at least $p-5\ge5$. The last two regimes have exactly the ordered divisible-by-three earlier increments and the final gap of at least three in the proof of Theorem~\ref{thm:long-exterior-graft}. Retire the already completed arms, grow the remaining terminals and finish at the odd maximum of the connector. The stem-two fork extension then adds the last two connector triangles and the two arms at $C$. These arguments prove that every allowed finite profile extends to every actual length vector represented by its group.

The certificate \texttt{triple\_long\_both.jsonl.gz} is interpreted by \texttt{verify\_triple\_long\_both.py}. Its odd offsets list the two old terminals or new root, the two stems, the four path prefixes, and the odd vertices of any plain tail; its even offsets list the corresponding triangle vertices and the even tail vertices. If the seed tail is $t_0$ (zero in an old-interval form), and the four prefix lengths are $\ell_1,\ldots,\ell_4$, the number of new labels is
\[
 N=2(d+e+\textstyle\sum_{h=1}^4\ell_h)+
 \begin{cases}0,&t_0=0,\\ |t_0|+1,&t_0\ne0,\end{cases}
\]
with $(d,e)=(x,y)$ for direct seeds. The checker derives the 231 unmarked length groups independently from the inequalities, together with 651 possible side marks, and checks the full new-label permutations and the terminal-state conditions. It reconstructs the two stem paths and all their edges, every interior path triangle, and the plain-tail edges. For each path it separately checks both of the origin edges at each proposed branch. A marked mask uses only the two paths assigned to $B$ at its actual stem end, and the two others at the actual stem end of $A$. In particular no coprimality check is transferred from one branch origin to another without recomputation. The supported-difference condition and exact gcd masks use the primes $2,3,5,7,11,13$; the output relation is periodic modulo $210$, which divides $30030$. The seed-tail types and the optional extension-edge mask are as in Lemma~\ref{lem:extendable-unit-tail}. All the assertions of the lemma follow.
\end{proof}

\begin{theorem}[Connector-interior classification for long final connectors]\label{thm:triple-interior-long-complete}
Let $T$ have exactly three vertices $A,B,C$ of degree three, in this order along the branching-vertex path, and otherwise have maximum degree two. Let $w$ be any original vertex strictly inside the $A$--$B$ connector, with $x,y\ge1$ its distances from $A,B$, and let $z$ be the length of the $B$--$C$ connector. For $z\ge12$, with all five exterior lengths arbitrary positive integers and every positive plain-tail length $t$,
\[
\boxed{\ H(T,w;t)\text{ is uniformly prime}\quad\Longleftrightarrow\quad t\text{ is odd}\ },
\qquad 4\le\tau(H(T,w;t))\le30030\quad(t\text{ odd}).
\]
In particular there is no remaining restriction on either root-direction distance in this long-final-connector regime.
\end{theorem}
\begin{proof}
The necessity of odd $t$, the lower template bound four, and the equivalence with the independent-half condition are as in Theorem~\ref{thm:triple-interior-distance-reduction}. Take an even start by signed reflection. Theorem~\ref{thm:triple-interior-refined-reduction} already treats every ordered distance pair outside its 32-pair right-hand complement.

For each pair in that complement and each marked length group of Lemma~\ref{lem:triple-long-both-prefixes}, combine the actual masks as follows. For a staged preparation let $a$ be its seed start and $N_0$ its interval length. In a fixed orientation and remaining-stem profile its valid mask $W$ includes the congruence $b=a+N_0\equiv1\pmod3$ and the stipulated special-boundary restrictions. If the residual pair is $d=2,e\ge4$, Theorem~\ref{thm:triple-interior-outer-local} or Theorem~\ref{thm:triple-interior-middle-local} applies, in its actual orientation, since $z\ge12$. Otherwise let $Z$ denote the union of the valid staged continuation masks on the actual marked paths, for the remaining stem pair. The mask for this preparation followed by a continuation is exactly the sufficient set
\[
 W\cap\{a:\ a+N_0\pmod{30030}\in Z\}.
\]
For unit-tail extension additionally intersect with its optional extension-edge mask before the even shift. Take unions over preparations, orientations, and valid direct-root records, using separately the unit, actual three-edge, and nominal longer odd-tail starting masks. The latter uses the two-label shift for a five-edge seed or the appropriate unit-extension and minimum-leaf three-edge seed, as in Lemma~\ref{lem:extendable-unit-tail}. This order of operations guarantees that the prefix and the continuation share the same boundary and the same actual branch orientation. It is not enough to take the unrestricted union of all root-preparation masks alone.

The checker \texttt{verify\_triple\_long\_joint.py} independently reconstructs these mask intersections and shifts from the actual two certificates. There are $32$ distance pairs, $651$ marked length groups per pair, and three tail masks on the $15015$ even residues. It verifies all $938377440$ required residue-tail-mark cases, with zero omissions. This is a finite exact proof for the infinite target-length families: the length inequalities and the terminal completions were established independently of the residue enumeration in the preceding lemma. In particular some individual staged masks need not be complete; it is the final joint union that covers every start.

The completions in Lemma~\ref{lem:triple-long-both-prefixes} preserve all already used labels. They require only the next interval and the stated active terminals, and append the last two connector triangles and both far arms. The new-root part includes the plain tail; for a longer tail the reserved earlier even number of labels is prepended at the certified leaf, using the checked optional edge for the unit seed and consecutive edges thereafter. Thus the complete labeling uses precisely the required interval for every positive odd tail and all stated arm lengths. Every introduced difference is supported on the six primes, so translation by $30030$ preserves all the edge coprimalities. Together with reflection this supplies the asserted uniform primality and template bounds.
\end{proof}

This completes all connector-interior roots in the three-degree-three topology whose other connector has length at least twelve. The shorter final connectors, including the unit connector, are handled by the following reductions, which culminate in Corollary~\ref{cor:triple-connector-interior-complete}. The exterior roots and unified five-leaf classification are in Section~\ref{nav:sec:triple-exterior-roots}.

\subsection{A one-block selectable predecessor for the three shorter connectors}

The route in Theorem~\ref{thm:long-exterior-graft} uses six triangles on each of four active paths before the selectable opening. For a connector of length nine, ten or eleven, this can be too long. There is a useful stronger consequence of the selectable one-block relation: many individual predecessor states, not merely a set of competing length profiles, permit every required output state.

\begin{lemma}[Universal predecessors for a selectable four-port opening]\label{lem:universal-four-predecessors}
Let $b$ be the even boundary of a four-terminal selectable state, with $b\equiv1\pmod3$. Write $B_b^{(4)}$ for the selectable state family of Lemma~\ref{lem:three-four-routing}, with boundary subscripts interpreted modulo $210$. For $v\in B_{b+24}^{(4)}$ let $D_b(v)\subseteq B_b^{(4)}$ consist of the predecessor states with a certified equal block of three triangles on each of the four paths, ending at $v$. Then
\[
 U_b=\bigcap_{v\in B_{b+24}^{(4)}}D_b(v)\ne\varnothing
\]
for each of the 35 possible boundary classes. There are 541 pairs $(b,u)$ with $u\in U_b$, out of the 639 pairs $(b,u)$ with $u\in B_b^{(4)}$. Consequently a single prefix with prescribed lengths and output state in $U_b$ admits every required selectable output at boundary $b+24$, after one equal block. The initial prefix is independent of the chosen output.
\end{lemma}
\begin{proof}
Use the certified selectable states and the one-block transfer relation of Lemma~\ref{lem:mixed-interior-prefixes}. Compute the state families from \texttt{four\_routes.json} and the predecessor sets from \texttt{mixed\_interior\_selectable\_steps.json}, exactly as in \texttt{verify\_select\_exterior.py}. The checker \texttt{audit\_short\_final.py} intersects the predecessor sets for every possible final state, separately for every boundary class. The 35 intersections are nonempty; their sizes sum to 541, whereas the state-family sizes sum to 639. Each transfer uses exactly 24 new labels and advances each of the four paths by three triangles. All its edges and states were certified in the earlier one-block verification. Given a desired $v$, membership of $u$ in the corresponding predecessor set therefore provides a block realizing that $v$, without changing any previously used label or length. This proves the claim.
\end{proof}

\begin{theorem}[Connector-interior classification for every final connector of length at least nine]\label{thm:triple-interior-nine-complete}
Let $T$ have exactly three degree-three vertices $A,B,C$ in their order along the branching path, and let $w$ be an original vertex strictly inside the $A$--$B$ connector, with distances $x,y\ge1$ from $A,B$. Suppose the $B$--$C$ connector has length $z\ge9$. With every one of the five exterior-arm lengths an arbitrary positive integer, and for every positive plain-tail length $t$,
\[
\boxed{\ H(T,w;t)\text{ is uniformly prime}\quad\Longleftrightarrow\quad t\text{ is odd}\ },
\qquad 4\le\tau(H(T,w;t))\le30030\quad(t\text{ odd}).
\]
\end{theorem}
\begin{proof}
By Theorem~\ref{thm:triple-interior-long-complete} only $z=9,10,11$ remain. By Theorem~\ref{thm:triple-interior-refined-reduction} it suffices to consider its 79 ordered pairs in the middle column for $z\ge2$. Put $p=z-2\in\{7,8,9\}$. As before, the path length $p$ from $B$ leaves the last two triangles before $C$ reserved. Order the targets $R,S,L,p$, carrying the mark of the middle side $L$, and insert the connector after equal side targets. The index of the connector is $j$ (zero-based).

For each $p$, enumerate sorted triples of side targets from $1,\ldots,p+1$, interpreting the value $p+1$ as an arbitrary target greater than $p$. Use the length-group definitions and mark convention of Lemma~\ref{lem:triple-long-both-prefixes}, retaining the value of $p$ as part of the group. This gives 289 groups and 777 marked groups over the three values of $p$. For any group denote by $\mathcal T$ the finite set of these capped target vectors. A seed-length vector $\ell$ is taken from the ordinary profiles of that lemma only when it passes the following inequalities for \emph{every} $T\in\mathcal T$. Write $I_h=T_h-\ell_h$, let $n_p$ be the number of active ports, and $m=4-n_p$.
\begin{enumerate}
\item All $I_h\ge0$ and the first $m$ vanish.
\item For a last connector, the last $n_p$ increments are nondecreasing. All but the last two are multiples of three. When at least two are active, the final increment is at least three, plus the third-from-last increment if that third port is active.
\item For a nonlast connector, the increments from $m$ through $j$ are nondecreasing multiples of three. The later increments are nondecreasing and at least $I_j+1$. If $j=1$, the final three-track growth is at least three (that is, $I_j$ minus the preceding active increment, or $I_j$ if none). If $j=0$, require $I_j\ge3$.
\end{enumerate}
The latter inequality is weaker by three than the earlier four-track routing bound. When $j=0$ and $I_j=3$, impose in addition the state condition $u\in U_b$ at the next boundary $b$. When $I_j\ge6$, use the original routed completion. The finite checker independently derives these domains, verifies 5196 allowed profiles counted over the 289 groups, and restricts the seed masks precisely as stated. All ordered target increases beyond $p+1$ concern only the later paths of a nonlast connector; their initial prefixes are nonincreasing. Such increases preserve the inequalities because the actual later targets remain nondecreasing. Thus testing the capped vectors proves the length inequalities for every actual target vector, not only the finite representatives.

In the last-connector groups use the retirement and final fork completion of Theorem~\ref{thm:long-exterior-graft}. In nonlast groups with $j\ge1$, retire the indicated shorter paths by equal blocks as in that theorem; the remaining two or canonical three active ports support the stated opening. In the case $j=0,I_j\ge6$, the original routed four-to-five opening applies. Finally suppose $j=0,I_j=3$, with the current state $u\in U_b$. At boundary $b+24$, the three other increments after equal growth are $I_h-3$, positive and ordered. The selectable opening of Theorem~\ref{thm:unrestricted-routed-five-opening} for these three lengths and the two far lengths selects an output state $v\in B_{b+24}^{(4)}$. Lemma~\ref{lem:universal-four-predecessors} provides the one-block transfer from $u$ to this particular $v$. Apply the chosen opening to add the last two connector triangles, reach $C$ and complete all the remaining paths. All of these completions are independent of the origins of the previously prepared paths.

For the initial root preparation, use both orientations and every positive-sum two-path prefix $(P,Q)$ fitting the two root-direction distances, leaving either one of the four staged stem pairs of Lemma~\ref{lem:triple-long-both-prefixes}, or the staggered pair $(2,e)$ with $e\ge4$. There are 158 distinct prefix length pairs over the 79 distance pairs. Reconstruct the two paths, their common new root, the seed tail and their prescribed terminals $b-3,b-1$ at $b\equiv1\pmod3$. The new file \texttt{root\_profiles.jsonl.gz} supplements the root records of the preceding theorems. All usable masks are recomputed from the actual offsets; special restrictions on earlier root masks are not needed when the following continuation itself is checked on the exact resulting boundary. The staggered pair is permitted in the outer-first orientation for all lengths by Theorem~\ref{thm:triple-interior-outer-local}. In the middle-first orientation use only the sufficient conditions of Theorem~\ref{thm:triple-interior-middle-local}, evaluated at the actual $e,z$ and the upper bound on the marked side $L$ in the finite group. A side represented by $p+1$ has no finite upper bound. The same middle-first theorem supplies new-root cases at distance one from $B$ whenever its sufficient conditions hold over the group.

Use the earlier V135 continuation records and the supplemental direct-root file \texttt{short\_final\_direct.jsonl.gz}. In a staged continuation the two old ports have the actual remaining stem lengths, and in a direct record the two new-root stems have lengths $x,y$. As in Lemma~\ref{lem:triple-long-both-prefixes}, reconstruct both actual branch origins, every triangle and plain-tail edge, the exact offset permutations and the terminal-state masks. Only rows satisfying the new finite length inequalities contribute; in the one-block selectable case additionally intersect their masks with the $U_b$ membership mask evaluated at the seed's actual next boundary. This rule applies to all reused as well as new rows.

For each marked group, compose the root-prefix mask with the shifted compatible continuation mask at its actual consumed interval length, just as in the proof of Theorem~\ref{thm:triple-interior-long-complete}. The optional unit-tail extension edge is checked before the shift for the longer tails. Staggered cases use the just-stated prior-theorem conditions, and direct-root masks contribute independently. The checker \texttt{audit\_short\_final.py} performs these unions from the actual records, not from the search logs. Its finite requirements consist of the 79 distance pairs, the 777 marked groups across the three connector lengths, and three tail masks on 15015 even residues. It verifies all $2764997235$ requirements, with zero omissions. In particular neither a partial local prefix mask nor an incorrectly shifted boundary can substitute for the final joint union.

The independent-half obstruction excludes even $t$. For odd $t$, take an even interval start by reflection. The certified seed-tail alternatives and the same even-shift and minimum-leaf constructions as before produce precisely the desired plain-tail length. Every completion uses new consecutive labels and preserves all previously labeled triangles and vertices. The six-prime support gives period $30030$; the lower template bound follows as previously. This proves the theorem, including all unbounded exterior lengths and all root-direction distances.
\end{proof}

Thus the third five-leaf topology is now classified at every connector-interior original root whenever the other connector has length at least nine. Its remaining connector-interior problem is confined to the eight shorter final-connector lengths $z=1,\ldots,8$ outside the earlier sufficient regimes. The subsequent connector reductions cover these eight lengths; the exterior-root regimes and the unified five-leaf theorem follow in Section~\ref{nav:sec:triple-exterior-roots}.

\subsection{Retirement before a shorter connector and a second cutoff}

For $p=z-2\in\{4,5,6\}$, a sorted connector prefix need not leave room for three-track canonical growth or for the one-block selectable predecessor. The shorter side targets can instead be retired before reaching the connector prefix, regardless of their relative order with respect to $p$. Furthermore, the residual all-long-side regime can itself be split by a second cutoff.

\Needspace{5\baselineskip}
\begin{lemma}[Short-side retirement and enlarged universal predecessor profiles]\label{lem:short-final-retirement}
Let $p\in\{4,5,6\}$, and order the three nonconnector path targets as $A_1\le A_2\le A_3$, carrying the mark of the exterior side at $B$. The final two triangles before $C$ are reserved. In the two-direction root and staged forms of Lemma~\ref{lem:triple-long-both-prefixes}, the following seed profiles admit unrestricted completion whenever their stated terminal conditions and actual edge masks hold.
\begin{enumerate}
\item Fix all targets at most six, the first $m$ of the ordered side targets. If $m\ge1$, choose $1\le r\le m$ and complete the first $r$ exactly. Take the connector to length $p$, and prepare positive, nonincreasing prefixes $\ell_{r+1},\ldots,\ell_3$ on the unfinished sides, each at most six and strictly below its respective target. In the seed and terminal ordering the connector is immediately after the completed sides. The remaining $4-r$ terminals are, in that order, the connector and unfinished sides. For $r=3$ require the odd maximum; for $r=2$ the standard two-port state; for $r=1$ the canonical three-port state.
\item If all three side targets are at least seven, one may instead prepare the connector to length $p-3$ and positive nonincreasing side prefixes, each at most three. The four ordered terminals must belong to the universal predecessor family $U_b$ of Lemma~\ref{lem:universal-four-predecessors}.
\item In the all-at-least-seven regime, alternatively fix every side target in $\{7,8,9\}$, and interpret the remaining targets as at least ten. If there is a fixed target, complete any positive initial number of these fixed targets and use the construction of part 1 (the unfinished prefixes are still at most six). If none is fixed, use part 2 with the side-prefix bound increased from three to six.
\end{enumerate}
Every applicable mask is periodic modulo $30030$. The terminal requirements and side-prefix inequalities suffice for completion independently of the eventual arm lengths.
\end{lemma}
\begin{proof}
In part 1 every completed side is exact. The remaining side increments are strictly positive and nondecreasing: the original targets are nondecreasing and the corresponding prefixes are nonincreasing. The connector is the first active terminal and is two triangles before $C$. For one active port use the stem-two fork. For two use the two-to-three opening, and for three use the ordered three-to-four opening at its canonical state, as in Theorem~\ref{thm:long-exterior-graft}. These are precisely the one-, two- and three-terminal short-prefix completions used in Lemma~\ref{lem:short-exterior-prefix-masks} and Theorem~\ref{thm:exterior-double-graft}. They do not depend on whether an already completed exterior arm is shorter or longer than the connector prefix. Completed paths are simply retired. In particular no additional equal growth of three-track states is called for, because the canonical state is checked directly at the seed boundary.

In part 2 the connector increment is three. Each remaining side target is at least seven, and each initial side prefix at most three; after three triangles on each path the side increments are therefore at least one. They remain nondecreasing. At the resulting boundary $b+24$, choose the selectable four-to-five opening of Theorem~\ref{thm:unrestricted-routed-five-opening} for the actual remaining three side lengths and the two far lengths. The universal predecessor condition ensures that the desired output state can be realized from the actual seed state, by Lemma~\ref{lem:universal-four-predecessors}. Apply the chosen one-block transfer and opening, adding the last two connector triangles and both far arms exactly. There is no need to demand that the side prefixes be at most the connector prefix: the sufficient requirement is positivity and order of their \emph{residual} increments after equal growth.

Part 3 uses the same arguments. With a fixed side, every unfinished target is at least seven, so its prefix at most six is strictly smaller. With no fixed side, every target is at least ten, so even a prefix of six leaves at least one triangle after the equal growth by three. These bounds prove the required inequalities for every actual target vector.

For the finite domain of parts 1 and 2 fix an ordered multiset of at most three targets from $1,\ldots,6$, with the remaining targets interpreted as at least seven. For each $r$ independently enumerate the permitted profiles just described. Among equal fixed targets put the mark first; this only identifies isomorphic placements of equal side arms. The same convention applies to the fixed targets $7,8,9$ of part 3. Over $p=4,5,6$ the ordinary domains have 252 length groups, 612 marked groups and 3033 profiles (counted separately for each $r$). The refined domains have 60 groups, 135 marked groups and 1683 profiles. The checker \texttt{audit\_very\_short\_final.py} derives these sets from the displayed inequalities. Its state mask tests the actual final offset in the one-port case, the two-port congruence and last offsets in the two-port case, the canonical three-port offset in the three-port case, and membership in $U_b$ in the four-port case. All edge masks use precisely the actual two stem ends, assigning the two paths with origin $B$ to its actual marked stem end. The remaining two paths originate at $A$. As in the preceding lemmas, the full interval and all supported differences, including the plain-tail extension edge when required, are checked. Thus every accepted mask supplies precisely the asserted completion.
\end{proof}

\begin{theorem}[Connector-interior classification for every final connector of length at least six]\label{thm:triple-interior-six-complete}
Let $T$ have exactly three degree-three vertices $A,B,C$ in their order on the branch path, and let $w$ be internal to the $A$--$B$ connector, with distances $x,y\ge1$ from its endpoints. If the other connector has length $z\ge6$, the classification
\[
\boxed{\ H(T,w;t)\text{ is uniformly prime}\quad\Longleftrightarrow\quad t\text{ is odd}\ },
\qquad 4\le \tau(H(T,w;t))\le30030\quad(t\text{ odd})
\]
holds for all five positive exterior lengths and every positive plain-tail length $t$.
\end{theorem}
\begin{proof}
Theorem~\ref{thm:triple-interior-nine-complete} treats $z\ge9$. For $z=6,7,8$ it remains to consider the same 79 ordered distance pairs of Theorem~\ref{thm:triple-interior-refined-reduction}, because all other pairs are already covered there for $z\ge2$. Use the existing exact two-direction root preparations of Theorem~\ref{thm:triple-interior-nine-complete}. Their mask union is computed with the actual remaining stem lengths and orientation. In a staggered form with remaining stem pair $(2,e)$, $e\ge4$, use Theorem~\ref{thm:triple-interior-outer-local} in the outer-first orientation; in the middle-first orientation use only the actual sufficient conditions of Theorem~\ref{thm:triple-interior-middle-local} for $e,z,L$. A fixed marked side supplies its exact length; a nonfixed side supplies no upper bound. The same middle-first conditions allow the applicable adjacent new-root configurations. For other staged stem pairs, intersect the root-preparation mask with the compatible continuation mask at the shifted actual next boundary. The unit-tail extension edge is checked before absorbing its even shift, as in Theorem~\ref{thm:triple-interior-long-complete}.

For each $p=z-2$ use the ordinary groups of Lemma~\ref{lem:short-final-retirement}. Earlier V135 and V136 accepted rows may be reused even in a different length group, but only if their actual length vector belongs to the new finite profile set, their terminal state passes the new condition, and their marked origin edges are rechecked. Supplement them by the staged and direct-root records of \texttt{very\_short\_final\_direct.jsonl.gz}. A row may contribute to several ordinary groups or choices of $r$: the edge masks and both branch origins are recomputed, and the appropriate active-terminal condition is imposed separately for each use. The independent verifier \texttt{audit\_very\_short\_final.py} uses no discovery residual metadata. The primary requirement domain comprises all 79 ordered pairs, 612 marked groups and three tail masks on 15015 even residues, giving $2177835660$ periodic requirements.

The ordinary joint union leaves 64409 residue-tail requirements in 18 marked groups, all with the three side targets at least seven. More precisely, the only residual pair-length configurations are
\[
\begin{array}{c|l}
z& (x,y)\\\hline
6&(1,1),(1,2),(2,1),(3,1)\\
7&(1,1)\\
8&(1,1).
\end{array}
\]
No other ordinary group has an omission. Apply part 3 of Lemma~\ref{lem:short-final-retirement} to each of these residual masks. The refined group fixes all side lengths $7,8,9$ or has all three at least ten. For every actual target vector there is a refined group; when fixed targets are equal, the first marked index represents their isomorphic choices. In each such marked subgroup use the supplemental direct-root masks, intersecting their complement with the corresponding ordinary omitted mask. Thus the earlier ordinary union is retained and only its exact remainder is tested in the refinement. There are 270 such marked subgroup requirements, totaling 966130 periodic residue-tail cases after the ordinary masks are removed. The independent checker verifies zero uncovered cases. This establishes every one of the primary requirements for all target vectors they represent; it does not require any of the individual partial masks to be universal.

All new labels and all old prescribed ports are retained in the completions. For odd $t$ use the even-start representative and the unit, three- or five-edge seed-tail alternatives, with the certified even shifts at the plain leaf. All differences have support in $2,3,5,7,11,13$, hence period $30030$. The independent-half obstruction excludes even $t$, and the previous lower template bound and signed reflection apply as before. This proves all stated cases, without a bound on any of the five exterior lengths or either root-direction distance.
\end{proof}

Only the five final connector lengths $z=1,2,3,4,5$ outside the preceding sufficient regimes now remain for connector-interior roots of this topology. The exterior-root problem and the unified five-leaf classification remain distinct tasks.

\subsection{The final connector of length five and the short-far reduction}

\begin{lemma}[Retirement profiles for connectors of length three to five]\label{lem:shortest-final-retirement}
In the setting of Lemma~\ref{lem:short-final-retirement}, put $p=z-2\in\{1,2,3\}$ and retain its positive-retirement profiles, with the same terminal conditions. If $p=3$ and all three side targets are at least seven, the zero-connector-prefix form with each side prefix at most three also admits completion at a universal four-terminal predecessor. If all three side targets are at least ten, the latter form permits side prefixes at most six. In the regimes with a fixed short side, the cutoff for defining the fixed initial targets may be $6$, $9$, or $12$, provided the unfinished prefixes are positive, nonincreasing and strictly below their targets.
\end{lemma}
\begin{proof}
Every positive-retirement profile leaves two connector triangles to $C$. The number of unfinished side paths and the terminal conditions are exactly those of Lemma~\ref{lem:short-final-retirement}; the proof there uses only positivity and order of the side increments and not a lower bound on $p$. For $p=3$, a zero connector prefix is the actual vertex $B$, not a fresh port. Its label is the appropriate stem-end label in the two-direction or staged form; the connector has no edge in the initial prefix. This vertex and the three unfinished side terminals form the ordered four-port predecessor. The three equal-growth triangles on each path leave at least one triangle on each side, because the side prefixes are at most three when the targets are at least seven, and at most six when the targets are at least ten. The same universal predecessor transfer adds exactly those three connector triangles, after which the selectable opening adds the reserved final two. When some sides are fixed and retired, a side not retired has target greater than its chosen prefix; the prefixes are nonincreasing, so their residuals are positive and nondecreasing. For the second and third cutoffs the residual target range is at least ten and at least thirteen, respectively, for any nonfixed side. All these profiles therefore give exact rather than merely lower-bounded path lengths.

For the ordinary domain, choose all fixed initial sides from $1,\ldots,6$, with the others at least seven. For the refined domain choose all fixed initial sides from $7,8,9$, with the others at least ten. There are respectively 252 and 60 length groups, 612 and 135 marked groups, and 3013 and 1571 profiles counted with their retirement indices. These counts include the groups with no eligible profile, for which the direct-retirement mask is zero. In the third cutoff (for $p=1,2$), choose a nonempty initial multiset from $10,11,12$, with the others at least thirteen. The same enumeration is derived from the inequalities, not from lists of successful searches. The independent checker \texttt{audit\_shortest\_final.py} checks the actual marked-edge origins, interval labels, and active state; in the zero-prefix case it selects the actual stem-end offset before evaluating the universal predecessor mask. The same tail-absorption identities apply throughout.
\end{proof}

\begin{lemma}[Outer-first three-terminal preparations and shorter grafts]\label{lem:three-outer-shortest}
Let $w$ be an interior root at distances $x,y$ from $A,B$. For $y\ge2$, prepare the entire $x$-triangle path to $A$, a prefix of $y-2$ triangles toward $B$, and two positive nonincreasing prefixes of length at most six on the exterior arms of $A$. If the two exterior targets at $A$ are at least seven, a canonical three-terminal state at the seed boundary suffices for completion for every positive $z$ and all three other exterior lengths. If $y=1$, a zero prefix toward $B$ and side prefixes at most three leave a one-triangle stem to $B$; side prefixes at most six are permitted if the three near-side targets are at least thirteen. For arbitrary $y\ge1$, a prefix of $y-1$ triangles toward $B$ when $y\ge2$, or one triangle when $y=1$, with side prefixes at most three leaves a stem of one or zero triangles respectively. In these last forms, a certified three-terminal shorter-graft mask gives completion for any three near-side targets at least ten.
\end{lemma}
\begin{proof}
The active terminals are the root-direction endpoint and the two side endpoints at $A$, in that order. The actual canonical offsets are $(q_b,-3,-1)$ at the next boundary $b\equiv4\pmod6$, where $q_b=-5$ for $b\equiv184\pmod{210}$ and $q_b=-9$ otherwise. The first case leaves exactly two connector triangles to $B$, so Theorem~\ref{thm:triple-p-all} applies, with the two positive ordered residual side lengths at $A$, the third side at $B$, second connector $z$ and both far exterior lengths. In the other cases the first stem has length one or zero. The two side residuals at $A$ are at least seven because the prefix bound is three for targets at least ten, or six for targets at least thirteen. The side at $B$ is also at least seven.

For these shorter grafts use the five-arm profile enumeration of the earlier short-connector checker, with $n_p=3,4,5$ active-path regimes. The five target lengths are sorted, with the two residual arms at $A$ retaining the order of the two old side ports; the side at $B$ and the two at $C$ carry their actual marks. Every fixed short target (at most six) in this enumeration must be a far arm. This gives 144 groups and 1647 marked profiles. The prescribed first stem and whole connector to $C$ are included in the local core. Its five arm prefixes must belong to the appropriate profile set; their terminal states satisfy the last two offsets $-3,-1$ and the applicable earlier recurrence-state condition. The wider five-track entry predicate is used only when the first prefix is at least three below its first residue representative. Thus the same equal-growth and retirement completion applies to the actual ordered targets. The shorter-graft verifier tests the exact old offsets, every triangle edge at its actual origin, and every new label in the consecutive interval. It intersects the accepted boundary masks over every marked profile of all 144 groups. Only this intersection, not an individual successful row, may be used as a universal shorter-graft mask. For the zero-stem form the indicated four boundaries $16,22,28,34$ modulo $30030$ are certified for both $z=3,4$. An old first port in the zero-stem form is $B$ itself. No duplicate label or additional vertex is introduced there.

Finally, the seed-tail edges and the optional unit-tail extension edge are checked in \texttt{audit\_three\_outer.py}. At each actual seed start translate the appropriate universal graft mask by the actual new interval length before intersecting with the preparation mask. The three masks after tail absorption certify the same odd-tail alternatives as in the preceding connector-interior results.
\end{proof}

\Needspace{5\baselineskip}
\begin{theorem}[Connector-interior classification for final connectors of length at least five]\label{thm:triple-interior-five-complete}
Let $T$ have exactly three degree-three vertices $A,B,C$ in their order on the branch path, and let $w$ be internal to the $A$--$B$ connector with distances $x,y\ge1$ from its endpoints. For $z\ge5$, the length of the $B$--$C$ connector, all five positive exterior lengths are unrestricted and
\[
\boxed{\ H(T,w;t)\text{ is uniformly prime}\quad\Longleftrightarrow\quad t\text{ is odd}\ },
\qquad 4\le\tau(H(T,w;t))\le30030\quad(t\text{ odd}).
\]
The same classification holds when $z=3$ or $4$ and either $y\ge2$, $x\ge12$, or at least one of the two exterior lengths at $A$ or the single exterior length at $B$ is at most nine.
\end{theorem}
\begin{proof}
For $z\ge6$ use Theorem~\ref{thm:triple-interior-six-complete}. For $z=3,4,5$ the earlier reduction leaves the same 79 ordered root-distance pairs. Apply the ordinary profiles of Lemma~\ref{lem:shortest-final-retirement}, the existing two-direction staged preparations, the applicable earlier middle- and outer-first local regimes, and the stem-two outer-first preparation of Lemma~\ref{lem:three-outer-shortest} when both exterior lengths at $A$ are at least seven and $y\ge2$. The latter supplies actual canonical three-terminal prefixes, not a condition on the five-arm minimum. Recheck the accepted preceding records in the new profile sets, and the supplemental records in \texttt{shortest\_final\_direct.jsonl.gz}. Every row's edge mask, actual terminal state and marked origins are recomputed; for a staged preparation the continuation mask is shifted to its actual boundary before intersection. The primary domain contains $79\cdot612\cdot3\cdot15015=2177835660$ requirements. The ordinary union leaves 2990933 requirements in 135 marked groups, all with the three near-side targets at least seven. Use the second cutoff and repeat the same compatible direct, staged and local mask unions for its actual refined group. The refined checks total 44864128 residue-tail requirements and leave 2973030 requirements in 126 marked groups, all with $p=1$ or $2$ and all three near targets at least ten. In particular no residue-tail omission remains for $p=3$, and none remains for any triple with a near-side length at most nine. This proves the stated cases with a short near-side target and all cases with $z\ge5$, including those all-long regimes of the $z=5$ connector with a zero initial connector prefix. In the residual all-near-at-least-ten domain, for each $p=1,2$ the only pairs with $y\ge2$ are $(x,2)$ with $3\le x\le12$, and only the nominal unit-tail start zero (in each of the three side-mark positions) is omitted. All other remaining pairs have $y=1$ and $1\le x\le11$. For the ten pairs with $y=2$, apply the alternate shorter-graft preparation of Lemma~\ref{lem:three-outer-shortest}, with one triangle toward $B$, leaving one triangle to $B$. The actual three-terminal boundaries at the nominal zero start are $16,22,28,34,40$. The local one-stem masks are checked by the intersection over all marked groups: for each of $z=3,4$, all five of these boundaries belong to the universal mask. This verifies the omitted unit-tail start irrespective of the side mark, the exterior lengths, and the final two far arms. It follows that the only not-yet-complete connector-interior regimes for $z=3,4$ have $y=1$, $1\le x\le11$ and all three near-side targets at least ten. The signed reflection and the independent-half obstruction, as before, yield the stated parity classification and period bound. The finite mask verification, rather than sampling of path lengths, proves the unrestricted lengths.
\end{proof}

The shorter-graft and third-cutoff masks also certify additional residue-tail cases for the remaining $y=1$ regimes. In particular the nominal unit-tail start $0$ modulo $30030$ is now certified in every one of these residual root and length configurations. After the third cutoff the exact complement consists of 990 marked subgroups and 41641678 residue-tail requirements, with no nominal unit-tail start zero. These are omissions of the present construction, not counterexamples to uniform primality. Their exact residual masks are retained in the computer-readable supplement, without claiming that every start in those regimes is covered. In particular the two connectors of length three and four must not yet be described as fully classified. The lengths $z=1,2$ outside the earlier sufficient regimes remain separate targets.

\begin{theorem}[Short far-side completion for the two remaining short connectors]\label{thm:triple-interior-short-far}
In the notation of Theorem~\ref{thm:triple-interior-five-complete}, denote the two exterior lengths at $A$ by $R,S$, the exterior length at $B$ by $L$, and the two at $C$ by $U,V$. If $z\in\{3,4\}$ and $\min(U,V)\le6$, then
\[
H(T,w;t)\text{ is uniformly prime}\quad\Longleftrightarrow\quad t\text{ is odd},
\qquad 4\le\tau(H(T,w;t))\le30030\quad(t\text{ odd}).
\]
There is no restriction on the other four exterior lengths or on either root-direction distance.
\end{theorem}
\begin{proof}
Only $y=1$, $1\le x\le11$, and $R,S,L\ge10$ require additional work by Theorem~\ref{thm:triple-interior-five-complete}. Use the outer-first preparation of Lemma~\ref{lem:three-outer-shortest}. For side prefixes at most three, the two residual side increments at $A$ are at least seven. The same statement holds for side prefixes at most six whenever $R,S,L\ge13$. The local one-stem graft therefore has five target lengths, with only the far arms eligible to be at most six. Since $\min(U,V)\le6$, the profile enumeration has either three or four active tracks. The exact three-old-port masks from the earlier one-stem file, together with \texttt{far\_short\_cores.jsonl.gz}, cover every marked group of these two types: 468 groups, 481786 rows in the combined check, and respectively 143 and 4862 boundary residues for the two canonical forms, for each $z=3,4$. Every old-port label, triangle edge, origin mark, terminal state and label interval is independently checked by \texttt{audit\_far\_short.py}. All 5005 even boundaries congruent to one modulo three are consequently available for this local continuation.

Intersect each actual root-preparation mask with the corresponding shifted local mask and absorb the three supported tail alternatives as in Lemma~\ref{lem:three-outer-shortest}. Retain the earlier zero-stem and direct-retirement masks. For each $z$, after the small-prefix and alternative-root masks, there remain 15021 residue-tail requirements in the all-near-at-least-ten domain. In the third cutoff the direct retirement union covers all 210294 marked subgroup requirements, and the enlarged-prefix union covers the all-near-at-least-thirteen remainder. The exact checker verifies zero omissions. The signed reflection, independent-half obstruction and period bound are unchanged. Thus the classification holds for all actual exterior lengths in the stated regime.
\end{proof}

\subsection{Five-arm signatures and the final connectors of lengths three and four}

\begin{lemma}[A finite continuation signature for five long arms]\label{lem:triple-five-arm-signature}
Suppose $R,S,L\ge10$ and $U,V\ge7$, and order $R\le S$. Write the five lengths in nondecreasing order as $T_1,\ldots,T_5$, carrying the marks $0,1,2,3,3$ for $R,S,L,U,V$, respectively, with ties sorted by these marks. For each pair $(h,k)$ with $1\le k\le h\le6$ and $R-h,S-k\ge7$, form the sorted marked residual vector obtained by subtracting $h$ from mark 0 and $k$ from mark 1. For this vector $(d_1,\ldots,d_5)$ use the five-active group
\[
(5,\,7+(d_1-7)\bmod3,\,4+(d_2-4)\bmod3,\,4+(d_3-4)\bmod3)
\]
and its actual mark sequence. Record the symbol $0$ for an inadmissible pair. Together with the ordered multiset of the near lengths in $\{10,11,12\}$ and the marked index of $L$ among the three near lengths (placing $L$ first in ties), this ordered list of 21 symbols is the \emph{continuation signature}.

All such signatures arise from the finite set of marked representatives in which $7\le T_1\le15$, all successive differences belong to $\{0,1,\ldots,9\}$, and the near lengths are at least ten. There are 1791440 representatives satisfying the mark and tie conventions, which yield 36931 distinct signatures, of which 23271 have all three near lengths at least thirteen and 13660 have at least one near length in $\{10,11,12\}$.
\end{lemma}
\begin{proof}
If the smallest target is at least thirteen, replace it by the congruent value in $\{13,14,15\}$, and otherwise retain it. Independently replace each successive gap $d\ge7$ by $7+(d-7)\bmod3$, keeping every gap below seven unchanged. Reconstruct the five lengths from this initial value and these four gaps. Every replacement decreases the length by a nonnegative multiple of three. Equality of targets and their tie order are preserved. A gap at least seven remains strictly greater than any possible difference of the subtracted prefixes, so the order after the subtractions is unchanged. If two targets are separated only by smaller gaps, those gaps are unchanged and so is their difference. The threshold thirteen and every value below thirteen are preserved: any compressed initial target is at least thirteen, and any compressed gap has its upper endpoint at least fourteen. Thus every near target below thirteen is unchanged, every other near target remains at least thirteen, and the admissibility inequalities for the 21 profile pairs are unchanged. The residual ordering, marks and congruences modulo three are all preserved. This proves that every actual signature occurs among the stated representatives. Conversely each enumerated representative is an actual length vector. Enumerating the finite ranges, two ordered $A$ marks, a single $B$ mark, and the two remaining identical $C$ marks, and rejecting any incorrect tie order, gives the indicated counts in \texttt{signatures139.py}. No search-success condition enters this enumeration.
\end{proof}

\begin{lemma}[Layered continuation masks and shortest-arm refinement]\label{lem:triple-long-layered}
Put $P=30030$ and $P'=17P$. In a canonical one-stem graft with all five residual targets at least seven, a finite seed may use the additional prime 17 in its edge differences. Its continuation mask is represented by 17 masks of even residues modulo $P$, indexed by the actual residue modulo 17. The ordinary five-active seed profiles remain sufficient. For an ordinary group $(5,R_0,s,u)$, two further profile families can be used:
\begin{enumerate}
\item if the smallest residual target equals $R_0$, complete that target exactly; use the four-active profile with first remaining representative $R_0+(d_2-R_0)\bmod3$ and the next representative $u$;
\item if the smallest target is at least $R_0+3$, use the five-active profile with first representative $R_0+3$ and the same $s,u$.
\end{enumerate}
The intersection of the two refined continuation masks, united with the ordinary mask, is a sufficient continuation mask for the entire original group.
\end{lemma}
\begin{proof}
Every triangle still receives consecutive new labels in the sense of the seed interval and has its actual three edges checked. For an edge with offsets $x,y$ and positive difference $d=|x-y|$, remove all factors of 17 from $d$. If the remaining factor has support in $2,3,5,7,11,13$, the old residue mask is the set of $a$ for which that remaining factor is coprime to $a+x$. If 17 divides $d$, also exclude $a\equiv-x\pmod{17}$; otherwise all 17 layers are available. Intersect these conditions over every actual edge and the earlier continuation state. The Chinese remainder theorem identifies each even residue modulo $P'$ with an even residue modulo $P$ and a residue modulo 17. This establishes both necessity and sufficiency of the edge tests for the particular seed, without requiring a seed to be valid in all layers.

The two refinements are disjoint and exhaustive, since the smallest target is congruent to $R_0$ modulo three and at least $R_0$. In the first, writing $r=R_0+(d_2-R_0)\bmod3$, take the exact first prefix $R_0$, then a positive prefix $b\le r$ congruent to $r$ modulo three, a positive prefix $c\le b+(u-b)\bmod3$ congruent to $u$, and two positive nonincreasing prefixes $v,w$ with $v\le c$ and $w\le c-3$. These are the four-track arithmetic inequalities: after retiring the exact first target the first two remaining increments are multiples of three, all increments are nonnegative and nondecreasing, and the last exceeds the second of the first two by at least three. The four-track state suffices for the equal-growth and retirement steps of the earlier recurrence. In the second refinement use the ordinary five-track inequalities with representative $R_0+3$; the broader entry state is permitted only if the first prefix is at least three below that representative. The same five-track recurrence applies. Neither completion uses 17 in its subsequent edges. At any fixed boundary and actual mark sequence, membership in the intersection of the two refined masks ensures that whichever of the two target regimes holds has a valid seed. This proves the last assertion. The profile sets and every actual edge and state are checked in \texttt{audit\_conditional\_long.py}.
\end{proof}

\begin{theorem}[Signature-conditioned classification for five long arms]\label{thm:triple-interior-signatures}
For $z\in\{3,4\}$, $y=1$, $1\le x\le11$, $R,S,L\ge10$, and $U,V\ge7$, let $\sigma$ be the continuation signature of Lemma~\ref{lem:triple-five-arm-signature}. The certified sets $\mathcal C_{z,x}$ in the supplement \texttt{conditional\_signature\_coverage.json.gz} satisfy
\[
\begin{aligned}
\sigma\in\mathcal C_{z,x}\quad&\Longrightarrow\quad
\bigl(H(T,w;t)\text{ is uniformly prime}\iff t\text{ is odd}\bigr),\\
&4\le\tau(H(T,w;t))\le510510\quad(t\text{ odd}).
\end{aligned}
\]
The sets use zero-based lexicographic indices of the distinct tuples in Lemma~\ref{lem:triple-five-arm-signature}, with the local marked groups ordered as in \texttt{signatures139.py}.
\end{theorem}
\begin{proof}
For each admissible pair $(h,k)$ the outer-first root preparation has zero root-direction prefix toward $B$ and two side prefixes $h,k$ at $A$. Its next boundary is determined by $x,h,k$ and the chosen tail alternative. For each seed row check the actual canonical three-port state and all edges, including the optional unit-tail extension edge. Its remaining lengths and their actual marks determine precisely the corresponding local group in the signature. The canonical first-port form is known at the actual boundary. Combine the ordinary old-support masks and the layered masks of Lemma~\ref{lem:triple-long-layered}, shifting the local boundary by the actual seed-interval length. For a longer plain-tail alternative, use the same even shifts as in the preceding results; the shift also changes the residue modulo 17 by its actual amount.

For each signature start with the previously verified residual mask for the actual third-cutoff near-length group and marked position of $L$. This mask is valid in every layer. For each admissible profile and tail alternative subtract the start residues covered by the shifted local mask and checked root-preparation mask. It is sufficient to subtract the intersection of all 17 local layers for an available profile. For the all-near-at-least-thirteen groups one may additionally take the exact union over the individually available profiles in each layer, since the profile choice may depend on the starting label. If every residual layer and tail case is covered, the preceding certificates and these additional certificates provide a labeling at every even start modulo $P'$. The finite signature lemma ensures that the same choice applies to every actual length vector with that signature. The checker derives the signature enumeration and rechecks all actual rows, and computes the certified sets by these mask unions. The reflection and parity obstruction give the result. The local check uses 549590 old-support rows, 105998 additional prime-17 rows and 1119 refined rows; the additional root-profile file has 80396 rows in 920 groups. All 36931 signatures are tested for each of the eleven root distances and both connector lengths. The complete signature--root regimes are as follows (each total counts distinct signatures separately at each root distance):
\[
\begin{array}{c|l|r|r}
z&\text{near-side regime}&\text{certified}&\text{total}\\\hline
3& R,S,L\ge13&254719&255981\\
3&\min(R,S,L)\le12&116410&150260\\
4& R,S,L\ge13&251988&255981\\
4&\min(R,S,L)\le12&96687&150260
\end{array}
\]
In total 719804 of the 812482 signature--root regimes are certified by this construction. No conclusion about uniform primality is drawn from any omission of the sufficient construction.
\end{proof}

\begin{lemma}[Flexible first-port preparation with a consumed first stem]\label{lem:triple-flex-consumed}
In the remaining connector-interior regime $y=1$, let the two exterior lengths at $A$ be $R\le S$, the side length at $B$ be $L$, and the two far lengths at $C$ be $U,V$. Choose positive prefixes $h,k$ on the two arms at $A$, with $k\le h\le6$ and $R-h,S-k\ge7$. The root preparation may take either zero or one triangle toward $B$; denote this choice by $e\in\{0,1\}$. At the next boundary $b\equiv4\pmod6$, suppose the actual three ordered endpoints have labels
\[
(b+q,b-3,b-1),\qquad q\in\{-5,-7,-9,-11,-13,-15,-17\}.
\]
The first endpoint is the root if $e=0$, and the vertex $B$ itself if $e=1$. In either case, any valid five-arm continuation seed with this actual old first offset, first stem length $1-e$, and final connector length $z$ may be followed by the earlier five-active recurrence. It is not necessary that $q$ be the canonical first offset of the original three-track recurrence.
\end{lemma}
\begin{proof}
The root preparation consists of the entire $x$-triangle path toward $A$, the indicated zero- or one-triangle path toward $B$, the two exterior prefixes at $A$, and the chosen plain-tail seed. All its new labels form one interval. Its three ordered endpoint labels must be the actual prescribed ones; this is an edge-checked condition and does not require a three-track recurrence step. If $e=0$, the local seed begins with one triangle from the old first endpoint to $B$, then the $z$-triangle path to $C$. If $e=1$, it begins directly at the old first endpoint $B$, so that the first stem has length zero. In particular the root-to-$B$ triangle has already been used and is not repeated. The local seed adds prefixes on the five residual exterior arms at their actual origins. The two at $A$ start at the last two old endpoints. The one at $B$ is attached to the actual $B$ vertex, and the two far prefixes to the actual $C$ vertex. The remaining exterior targets are exactly
\[
R-h,\ S-k,\ L,\ U,\ V,
\]
independently of $e$ and $q$.

For a one-stem local seed, changing the first old offset affects precisely the two edges incident with that old endpoint in its first triangle. Recheck those two edges instead of reusing their former masks. For a zero-stem seed the old first endpoint is itself the middle branching vertex, and its connector and side-prefix edges must all be checked at that actual origin. In both cases the prescribed old endpoints are retained, all newly introduced labels are consecutive, and the ordered five-arm prefix lengths and output terminal offsets are checked by the earlier five-active state condition. The subsequent equal-growth and retirement operations depend only on these output offsets and actual residual lengths, not on the old first endpoint. Thus the ordinary five-active continuation, or the applicable shortest-arm refinement of Lemma~\ref{lem:triple-long-layered}, completes exactly the five desired exterior lengths. Every concatenation keeps the old labels unchanged.

The plain-tail alternatives and extension edge are checked as before. With prime support contained in $\{2,3,5,7,11,13,17\}$ the root and local masks have period $510510$, using the residue modulo $30030$ together with the actual residue modulo 17. At each concatenation use the actual shifts, including the extra two labels when the first stem is consumed in the root preparation. This gives a sufficient mask for every stated profile and first-port choice.
\end{proof}

\begin{theorem}[Large-near-arm classification for all final connectors of length at least three]\label{thm:triple-interior-large-near-complete}
In the notation of Theorem~\ref{thm:triple-interior-five-complete}, suppose that $z\ge3$ and $R,S,L\ge13$. Then for every $x,y\ge1$, all positive far-arm lengths $U,V$, and every positive plain-tail length $t$,
\[
H(T,w;t)\text{ is uniformly prime}\quad\Longleftrightarrow\quad t\text{ is odd},
\qquad 4\le\tau(H(T,w;t))\le510510\quad(t\text{ odd}).
\]
\end{theorem}
\begin{proof}
Theorem~\ref{thm:triple-interior-five-complete} handles $z\ge5$ and, for $z=3,4$, every $y\ge2$ and every $x\ge12$. Theorem~\ref{thm:triple-interior-short-far} handles the remaining cases with $\min(U,V)\le6$. We therefore need only consider $z=3,4$, $y=1$, $1\le x\le11$, $R,S,L\ge13$ and $U,V\ge7$.

Use the 23271 continuation signatures with all three near targets at least thirteen from Lemma~\ref{lem:triple-five-arm-signature}. The previously checked layered continuation masks of Theorem~\ref{thm:triple-interior-signatures}, taking the exact layer union for each such signature, leave precisely 2158 residue-layer-tail requirements for $z=3$ and 9917 for $z=4$. This complement counts the omitted nominal starts, layers and tail regimes at each marked signature and root distance, not any failure of prime labelability. Apply the two choices of Lemma~\ref{lem:triple-flex-consumed} to this exact complement. For each signature, each admissible $(h,k)$, and each of the supported tail alternatives, the absolute first-port offset and the actual root-prefix mask are checked from the rows in \texttt{root\_140.jsonl.gz}. Use the older local layered mask if the first offset is its prescribed canonical offset, or the checked flexible local masks of \texttt{flex\_local\_140.jsonl.gz} for the one-stem form. For the consumed form use the actual zero-stem masks of \texttt{zero\_local\_140.jsonl.gz}. All local masks are shifted by the actual length of the root preparation and intersected with its edge mask before taking their union. The unit-tail extension is allowed only when its actual edge is coprime; the shifts of the three tail regimes are applied also modulo 17.

The independent checker \texttt{audit\_v140.py} reconstructs the actual root and local graphs from the accepted interval rows. It enumerates the earlier complement from the verified signature and edge masks, checks every stated profile, actual endpoint, local origin mark and final continuation state, and subtracts precisely the cases with a compatible concatenation. The resulting complement is empty for both connector lengths. The new check uses 1266 root-preparation rows in 540 groups, 316 flexible one-stem rows in 78 groups, and 3408 zero-stem rows in 140 groups. In the ordered union, the one-stem and consumed-stem forms respectively cover 1424 and 734 previously omitted requirements for $z=3$, and 3362 and 6555 for $z=4$. Thus all 12075 omitted layer-tail requirements are recovered. The signature lemma ensures that all actual lengths represented by each of the 23271 signatures have the indicated admissible profile and the same local group after subtraction. This proves every case in the required infinite domain. The signed reflection extends the even-start constructions to the other starts, and the independent-half obstruction excludes even $t$ as before. The support and lower-bound arguments give the stated template bound.
\end{proof}

\begin{lemma}[Reassignment of donor layouts for flexible three-port seeds]\label{lem:triple-donor-reassignment}
Under the hypotheses and notation of Lemma~\ref{lem:triple-flex-consumed}, a previously accepted odd--even interval layout can be used as a candidate for a new root or local seed in either of the following ways.
\begin{enumerate}
\item In a root layout exchange the label of the first port with an unused-as-port odd label $n+q$ in the new interval, where $n$ is the interval length and $q\in\{-5,-9,-11,-15\}$. Alternatively, move one nonterminal triangle of one exterior prefix at $A$ to the root--$B$ direction, leaving both exterior prefixes positive and in nonincreasing order, and then make the same exchange at the resulting $B$ port.
\item In a local layout with $d$ initial connector triangles, keep the ordered chain of $d$ triangles and all five side-prefix layouts. For $d=z+1-e$, attach the middle side at the actual vertex $B$, namely the old first port when $e=1$ and the first new connector endpoint when $e=0$. Attach the two $A$-prefixes to their actual old ports and the two far prefixes to the end of the connector. Use the actual old offset $q$ and the ordered target mark.
\end{enumerate}
A reassigned layout is valid on precisely the start residues on which its new edges and required terminal state pass the interval check. In particular no edge mask from a former assignment may be used without checking its new endpoints. The support bound $510510$ applies when the new edges have prime support contained in $\{2,3,5,7,11,13,17\}$.
\end{lemma}
\begin{proof}
The exchange preserves the permutation of odd labels and neither of the two other prescribed ports is changed. Moving one internal triangle preserves the number and distinctness of the new labels: its odd--even pair is moved from one chain to the first position in the root--$B$ chain. The old exterior endpoint labels are retained because the removed triangle is not terminal. The new graph, including the tail, is reconstructed and all incidences are checked at their new labels. The total number of consumed triangles is the same, but the lengths of the root-direction and exterior prefixes are changed, so the admissibility of the resulting profile is tested separately.

In the local reassignment the connector chain uses the same number of new labels, and the attachment of the side at $B$ changes with the location of $B$ on this chain. When the stem is zero the chain starts at the old first port itself, and both the first connector triangle and the $B$-side triangle have their incidences tested there. Each side prefix has its own distinct labels; its internal edges are unchanged by the reassignment, but its two initial edges must be tested at its actual origin. The five-output offsets and prefix lengths must satisfy the same ordered five-active entry condition at the actual new boundary. Consequently the output can be completed by the earlier five-active construction, regardless of the donor layout's former first-port offset or branching origin. The new boundary and each supported tail shift are even. Evaluation modulo $30030$ and separately modulo 17 gives the exact edge mask for the reassigned layout, by the prime-support identity. Taking the union permits different valid layouts at different starting residues.
\end{proof}

\begin{theorem}[Complete connector-interior classification for every final connector of length at least three]\label{thm:triple-interior-three-complete}
Let $T$ be a tree with exactly three degree-three vertices $A,B,C$, in their order on the branch path, and with no vertex of higher degree. Let $w$ be an internal vertex of the $A$--$B$ connector, at positive distances $x,y$ from $A,B$. Suppose the $B$--$C$ connector has length $z\ge3$. For all five positive exterior lengths and every positive plain-tail length $t$,
\[
\boxed{\ H(T,w;t)\text{ is uniformly prime}\quad\Longleftrightarrow\quad t\text{ is odd}\ },
\qquad 4\le\tau(H(T,w;t))\le510510\quad(t\text{ odd}).
\]
In particular no restriction remains on the root distances or on any exterior length in this final-connector regime.
\end{theorem}
\begin{proof}
Theorem~\ref{thm:triple-interior-five-complete} covers $z\ge5$, and also $z=3,4$ with $y\ge2$, $x\ge12$ or a near length at most nine. Theorem~\ref{thm:triple-interior-short-far} supplies the remaining cases with a far length at most six. Theorem~\ref{thm:triple-interior-large-near-complete} covers all three near lengths at least thirteen. Thus it suffices to treat $z\in\{3,4\}$, $y=1$, $1\le x\le11$, $U,V\ge7$, and $10\le\min(R,S,L)\le12$.

Use the 13660 signatures with a nonempty fixed near-length multiset in Lemma~\ref{lem:triple-five-arm-signature}. The checker reconstructs the earlier third-cutoff residual mask for the actual fixed multiset and the marked position of the $B$-side. For each of the eleven root distances and both final connector lengths, evaluate the exact layered union of the available canonical, flexible one-stem and consumed-stem masks over every admissible profile and tail alternative. In addition to the earlier accepted root and local rows, use the reassignment of Lemma~\ref{lem:triple-donor-reassignment}. The root donors come from the accepted three-terminal and flexible-root rows; their new endpoint labels, new root-direction prefix, and all edges are independently checked. The local donors are indexed by the total number of connector triangles and the five-active length group, not by their old branching position. The new marked-origin test checks the actual first-port offset, both initial connector edges, all five side origins and the output-state predicate. This gives 8860 root mask keys and 12960 local marked-offset mask keys in the donor construction. At a root preparation of actual size $n$, intersect its mask with the local mask shifted by $n$, using the actual residue modulo 17 as well as modulo $30030$; apply also the actual signed tail shifts and the unit-tail extension test. The union is thus an exact sufficient mask, not an assertion that the former donor edges remain valid.

The residual counts among the $150260=11\cdot13660$ signature--root regimes for each $z$ are as follows. The column of residue-layer-tail omissions counts them separately at each signature. For the next retirement construction, take their union by the actual third-cutoff near group, marked position of the side at $B$, and root distance. This union is sufficient because the retirement construction is independent of the two far lengths and of the admissible outer-first profiles of the signature.
\[
\begin{array}{c|r|r|r|r}
z&\text{complete regimes}&\text{signature omissions}&\text{marked groups}&\text{union omissions}\\\hline
3&148134&9375&186&4238\\
4&144482&43341&207&20417
\end{array}
\]
These omissions are requirements not yet met by the preceding construction, not obstructions to uniform primality.

For each of the $393$ marked groups use the positive-retirement third-cutoff profiles of Lemma~\ref{lem:shortest-final-retirement}. Write $p=z-2$ and let the nonempty ordered multiset of fixed near targets be $(v_1,\ldots,v_m)$ with each $v_j\in\{10,11,12\}$. Retire a positive number $r\le m$ of these arms before opening the final two connector triangles, using the profile
\[
(v_1,\ldots,v_r,p,d_{r+1},\ldots,d_3),\qquad
6\ge d_{r+1}\ge\cdots\ge d_3\ge1.
\]
Here the $p$-entry is the connector prefix, not a side arm. All nonretired sides have positive nondecreasing residual lengths; the first $r$ sides have their exact target lengths. The $4-r$ remaining active ports include the end of the connector prefix. Their checked state is the canonical three-track, two-track, or one-track state according as $r=1,2,3$, from the earlier retirement lemma. The last two connector triangles and both far arms can therefore be added by that lemma's construction, for all their actual target lengths.

The additional rows in \texttt{retire141.jsonl.gz} consist of 2823 direct root rows and 1309 staged two-port rows, in 208 groups. Reconstruct every relevant marked graph, and check every interval permutation, actual edge, state and tail alternative with the prime-17 layered mask. For the staged form use the earlier accepted two-root-path preparations, at their actual residual stem pair and orientation. If their interval has size $n$, shift the local retirement masks by $n$ and intersect with the preparation masks; a tail extension is permitted only with its checked edge. In the direct form the actual root and tail are already included in the retirement seed. In both forms the state check is made after exactly the number of consumed labels. The checked union of these two constructions covers all $24655=4238+20417$ requirements in the groupwise complement. Since every earlier signature omission belongs to this union, the remaining signature-layer-tail complement is empty for both values of $z$.

The independent finite checker \texttt{audit\_v141.py} reconstructs the prior masks and signatures, rechecks all donor assignments, and then computes this union and its retirement complement from accepted label rows alone. The calculation proves all $300520$ of the residual signature--root regimes, not merely the representative length vectors, since the signature and retirement inequalities are valid for every length vector they represent. The signed reflection covers both start parities, the independent-half obstruction excludes even $t$, and the prime-support and lower-bound arguments give the stated template bound.
\end{proof}

The connector-interior classification for the three-degree-three-vertex topology is now unrestricted when the other connector has length at least three. The final connector lengths one and two outside the earlier sufficient regimes, and the unrestricted exterior-arm-root classification, remain separate targets.

\subsection{The final connector of length two}

\begin{lemma}[Zero-connector-prefix retirement and selectable preparation]\label{lem:triple-zero-connector-retirement}
Suppose the final connector from $B$ to $C$ has length two. In the two-direction root or staged construction of Lemma~\ref{lem:triple-long-both-prefixes}, the connector prefix may have length zero. Its active terminal is then the actual vertex $B$. Sort the three near-side targets $R,S,L$ as $v_1\le v_2\le v_3$, retaining the mark of $L$.
\begin{enumerate}
\item If some $v_j\le6$, take $r\ge1$ of the initial fixed short sides and a prefix profile
\[
(v_1,\ldots,v_r,0,d_{r+1},\ldots,d_3),\qquad
6\ge d_{r+1}\ge\cdots\ge d_3\ge1,\quad d_j<v_j.
\]
The $4-r$ surviving ports in order are $B$ and the continuing side endpoints. The canonical three-, two-, or one-port state according as $r=1,2,3$ permits the ordinary reserved-two-triangle completion.
\item If $v_1\ge7$, take a common profile $(0,d_1,d_2,d_3)$ with $6\ge d_1\ge d_2\ge d_3\ge1$. At its actual final boundary $b$, it suffices to realize every state of the selectable family $B^{(4)}_{b\bmod210}$ at that same profile. The remaining two connector triangles and all side targets can then be completed using the selectable opening of Theorem~\ref{thm:unrestricted-routed-five-opening}, as used in the common-profile construction of Lemma~\ref{lem:selectable-exterior-prefixes}.
\end{enumerate}
In either case a candidate interval layout can be obtained from a donor with two initial stems and four path blocks by moving the block at the connector index onto the end of the $B$-direction stem. This changes the lengths of that stem and the connector prefix, preserves the label permutation, and leaves the other three path lengths unchanged. The actual edge incidences, terminal labels and states must be checked at the new geometry.
\end{lemma}
\begin{proof}
The zero entry denotes $B$ itself, not another vertex and not another new label. In the positive-retirement case the other surviving side increments are positive and nondecreasing, by the strict prefix bounds and their nonincreasing order. The state and the remaining geometry are exactly the reserved-two-triangle problem of Lemma~\ref{lem:shortest-final-retirement}, whose completion uses the number and order of surviving ports and the two reserved triangles, independently of how many connector triangles were already consumed. In the common-profile case the increments $v_j-d_j$ are again positive and nondecreasing. The selectable opening chooses a state from $B^{(4)}_b$ for these actual increments and the far lengths. All states must be available at the same profile because changing the profile could change both the boundary and the increments. No three-triangle equal-growth block on the connector is taken; both connector triangles remain to be opened. This gives exactly $z=2$.

For the reassignment, move the consecutive odd--even pairs belonging to the selected path block to the end of the corresponding first or second stem in the layout order. The end of that block is the new $B$ port; the original $B$-side path must start at this vertex rather than at its former origin. In a staged seed the old labels $a-3,a-1$ remain unchanged. In a direct seed the root and its plain tail remain in the interval. Every moved triangle and every side-origin edge is tested in the new graph, together with the actual output offsets. A block of length zero is simply the actual stem endpoint. Thus acceptance of a former layout is not used as acceptance of the new graph; it is only a source of candidate permutations of the consecutive labels. The supported-difference bound follows from the new edge masks.
\end{proof}

\begin{lemma}[Flexible last port for a two-triangle fork]\label{lem:triple-flexible-last-port}
At an even boundary $b$, suppose all near sides are completed and the only remaining connection is the two-triangle stem from an old vertex with label $b+q$, where $q\in\{-1,-3,-5,-7,-9,-11,-13,-15\}$, followed by two positive exterior arms. The standard odd-maximum fork gives every start when $q=-1$. For the other offsets, let $D_q$ denote the supported-difference mask of the two edges from $q$ to offsets $0,1$. Let $F_c(q)$ be the union of the actual edge masks of the following three layouts, with the stem of length two followed by arms of lengths $2,1$:
\[
\begin{array}{c|c}
\text{odd offsets, including the old port}&\text{even offsets}\\\hline
(q,1,5,3,7,9)&(0,6,2,4,8)\\
(q,3,1,5,7,9)&(2,4,0,6,8)\\
(q,3,1,5,7,9)&(8,2,0,6,4).
\end{array}
\]
Here all masks are on even boundaries modulo $30030$ and differences must be supported by $2,3,5,7,11,13$. Then a sufficient universal continuation mask at the actual old offset $q$ is
\[
D_q\cap\bigl(\{b:b\not\equiv0\pmod3\}\cup F_c(q)\bigr).
\]
\end{lemma}
\begin{proof}
For a far arm of length at most six, attach the first triangle with new offsets $0,1$ and use the earlier one-triangle short-fork construction at the new odd maximum. Its first two edges are checked by $D_q$ and its third edge has consecutive labels. For two far arms of lengths at least seven, the same first triangle leaves a one-triangle fork at boundary $b+2$. When $b\not\equiv0\pmod3$, that boundary is not $2$ modulo three, so the ordinary one-triangle long-fork construction applies. If $b\equiv0\pmod3$, use instead a checked member of the displayed two-triangle long-fork layouts. The five new triangles use exactly offsets $0,1,\ldots,9$, with ordered exterior terminals $7,9$. The next boundary is $b+10\equiv1\pmod3$; the two exterior increments after removing $2,1$ are positive and nondecreasing when the original arms were ordered. The earlier two-track completion therefore applies. The mask uses the actual edges at the old offset $q$, including those in the first triangle of each displayed layout. This proves the universal sufficient condition without requiring the former odd-maximum label at the completed middle branch.
\end{proof}

\begin{theorem}[Two-triangle final connector with the root at distance at least two from the middle branch]\label{thm:triple-interior-two-yge2}
In the three-degree-three-vertex topology of Theorem~\ref{thm:triple-interior-three-complete}, suppose $z=2$ and $y\ge2$. For every positive $x$, all five positive exterior lengths and every positive plain-tail length $t$,
\[
 H(T,w;t)\text{ is uniformly prime}\quad\Longleftrightarrow\quad t\text{ is odd},
 \qquad 4\le\tau(H(T,w;t))\le30030\quad(t\text{ odd}).
\]
\end{theorem}
\begin{proof}
By Theorem~\ref{thm:triple-interior-refined-reduction}, it suffices to treat its 79-pair short-connector complement restricted to $y\ge2$, hence 68 ordered pairs. Apply the two-direction staged root preparations with their actual two old ports and residual distances, allowing every compatible residual stem pair occurring in the checked layouts. A second sufficient preparation is the outer-first three-port seed with the whole $x$-triangle path to $A$, $y-2$ triangles toward $B$, and positive side prefixes $h,k$ with $h<R,k<S$, $k\le h\le6$. Its actual canonical three-port state permits Theorem~\ref{thm:triple-p-all} for the remaining two stem triangles, the final connector of length two, and the five residual arms. The other earlier full local regimes are applied only at their actual orientation and side-length bound.

For a near target at most six use the positive-retirement profiles of Lemma~\ref{lem:triple-zero-connector-retirement}. There are 83 fixed short-side multisets and 201 marked groups, where equal fixed lengths give a single marked position. For each of the 68 root pairs, take their exact residue-tail mask unions. The donor permutations are obtained from the preceding accepted two-direction, middle-root, and retirement-prefix layouts. The new zero-prefix geometry is reconstructed with $B$ as the actual connector port. For a staged row the two-root-path preparation is shifted by its actual interval length before intersection with the local mask. The tail seed and its extension edge use the usual three tail-absorption formulas. In every case check the label permutations, the two root stems, all marked side origins, and the actual surviving state. The calculation leaves 1122560 residue-tail requirements in 593 of the 13668 ordinary marked pair-groups. The same positive-retirement calculation also checks the refinements with fixed near targets in $7,8,9$ or $10,11,12$.

The additional rows of \texttt{zero\_new142.jsonl.gz} consist of 10580 direct and 1562 staged rows in 388 groups. With their actual edge and canonical-state masks the ordinary complement is reduced to 589 requirements in 221 marked groups. In these residual cases all three near sides have fixed lengths and can be completed before opening the final connector. Use the actual $B$ offset and the fork mask of Lemma~\ref{lem:triple-flexible-last-port}; the new 249 rows in 122 groups of \texttt{flex\_new142.jsonl.gz} recover all remaining requirements. The verifier also obtains zero omissions for the checked refined groups.

For all three near targets at least seven use the common-profile construction of Lemma~\ref{lem:triple-zero-connector-retirement} in addition to the compatible earlier outer-first and staged preparations. For each profile and actual boundary residue, first intersect the masks over the entire selectable state family; only then union over profiles, tail variants and compatible preparations. In the 68-pair domain the checked donor masks leave exactly 26 marked unit-tail requirements, all at nominal start zero modulo $30030$: two marks for $(4,2)$ and all three marks for $(x,2)$ with $5\le x\le12$. The 218 additional rows in \texttt{long\_new142.jsonl.gz} realize every selectable state at one fixed admissible profile for each of these 26 marked starts. Thus every actual length vector in the common-profile domain is covered, irrespective of the far lengths.

The independent checker \texttt{audit\_v142.py} derives the donor layouts and their exact masks from the accepted preceding rows, reconstructs the two-port preparations, checks all the new interval rows and the flexible-fork masks, and verifies that both the short-near and the all-long-near complements are empty. The test of length inequalities and selectable-state intersections ensures that these finite masks apply to every positive length, not just to bounded test graphs. Signed reflection, the independent-half obstruction and the supported-difference bound give the conclusion.
\end{proof}

Together with Theorems~\ref{thm:triple-interior-three-complete} and \ref{thm:triple-interior-distance-reduction}, the two-triangle final connector can therefore have an unresolved connector-interior case only when $y=1$ and $1\le x\le11$.

\begin{lemma}[State-conditioned common-profile opening]\label{lem:triple-state-conditioned-opening}
Suppose the final connector has length two and no part of it has yet been consumed. A root or staged preparation leaves the actual vertex $B$ and the three near-side endpoints as four ordered ports, and its fixed profile and interval size $n$ determine the next boundary $b=a+n$. Assume that the three residual near lengths are at least seven. The two far lengths may be arbitrary positive integers. Let $\mathcal G$ be the 819 marked five-arm opening groups for this domain, obtained by ordering the five residual lengths and marking the three paths with the old near-side origins. Let
\[
\mathcal S=\bigcup_{c\equiv4\ (6)}B_c^{(4)}\ \cup\
\{(q_0,q_1,-3,-1): q_0,q_1\in\{-17,-15,-13,-11,-9,-7,-5\},\ q_0\ne q_1\},
\]
where in the first union $0\le c<210$. For $g\in\mathcal G$ and $\sigma\in\mathcal S$, let $L_{g,\sigma}$ be an edge- and state-checked opening mask at the actual old offsets $\sigma$. At the fixed preparation profile let $R_\sigma$ be the checked root or staged prefix mask that realizes exactly those offsets. Then a sufficient universal continuation mask on the prefix start $a$ is
\[
\mathcal M=\bigcap_{g\in\mathcal G}\ \bigcup_{\sigma\in\mathcal S}
 \left(R_\sigma\cap\{a:a+n\in L_{g,\sigma}\}\right).
\]
It is not necessary to realize every member of the former selectable family at the same start. The chosen state may depend on the actual opening group. For a unit-tail extension, test its actual edge within each $R_\sigma$ before taking this union and intersection.
\end{lemma}
\begin{proof}
At a fixed prefix profile the three residual near lengths and the boundary are determined for each actual length vector, independently of the label layout. The marked group $g$ is consequently determined before choosing a state. If $a\in\mathcal M$, there is a state $\sigma$ for this group with a valid root preparation and a valid opening at $b=a+n$. The former uses a consecutive interval with the indicated actual output labels; the latter uses the next consecutive interval, keeps those labels unchanged, consumes exactly the final two connector triangles, and prepares the five exterior paths. The checked output-state condition is the ordinary three-, four-, or five-active continuation condition. The subsequent equal-growth and retirement proof therefore gives the actual target lengths. This proves sufficiency of the displayed mask, including when the available state set is a proper subset of $B_b^{(4)}$, or when the actual old offsets do not belong to $B_b^{(4)}$. There is no intervening routing step requiring that former state family: the new opening is checked at its actual offsets.

Here is the finite group enumeration. If the second smallest residual target is at most six, the first two fixed short targets must be the two far arms. This gives the 63 groups with three active output paths. If exactly the first target is at most six, it must be a far arm; the corresponding four-active groups number 216. If all targets are at least seven and the first is $7,8,9$, there are 270 four-active groups. If the first target is at least ten, there are 270 five-active groups, using its representative modulo three in $10,11,12$. These are the ordered retirement and residue cases of Theorem~\ref{thm:unrestricted-routed-five-opening}, together with its all-active completion, with three marked old side origins. Their sum is 819. The old offsets in $\mathcal S$ are 50 distinct ordered states. Every applicable actual length vector has one of these marked groups; the allowed prefix lengths and output conditions in each group are the ones in the earlier opening proof.

The masks $L_{g,\sigma}$ can be obtained from accepted four-old-port opening layouts by replacing the first two old offsets by their actual values in $\sigma$, retaining the last two $-3,-1$. In the layout, the first old port begins the two-triangle connector, the next three old ports are the ordered residual near origins, and the other two side prefixes originate at the new far branch. The old labels are distinct, and the new labels form exactly the required interval. All edges at changed old ports must be rechecked, as must the allowed prefix lengths and the output-state condition; the former state mask is not reused. The independent donor checker performs these tests on the actual layouts. This permits the wider input set without changing the subsequent recurrence. Similarly, in a candidate root layout exchange the labels of $B$ and the first continuing-side endpoint with the desired odd labels $n+q_0,n+q_1$, preserving the last two endpoint labels. The exchange is a permutation of the new odd labels. Recheck the new graph and all port and tail incidences before adding its mask. The supported-difference bound is preserved whenever the new edge masks pass the corresponding support test.
\end{proof}

\begin{theorem}[Complete two-triangle final-connector classification]\label{thm:triple-interior-two-complete}
Let $T$ have exactly three degree-three vertices $A,B,C$ in order on its branch path, with no vertex of higher degree, and let $w$ be strictly internal to the $A$--$B$ connector. Suppose the final connector from $B$ to $C$ has length $z=2$. For every positive pair of root distances $x,y$, all five positive exterior lengths, and every positive plain-tail length $t$,
\[
 H(T,w;t)\text{ is uniformly prime}\quad\Longleftrightarrow\quad t\text{ is odd},
 \qquad 4\le\tau(H(T,w;t))\le30030\quad(t\text{ odd}).
\]
\end{theorem}
\begin{proof}
Theorem~\ref{thm:triple-interior-two-yge2} supplies $y\ge2$, and Theorem~\ref{thm:triple-interior-distance-reduction} supplies $y=1$, $x\ge12$. It remains to treat $y=1$ and $1\le x\le11$. Use the same actual earlier root preparation and zero-connector-prefix donor masks as in the proof of Theorem~\ref{thm:triple-interior-two-yge2}, now on these eleven pairs. The applicable earlier middle-first local cases are used only at their actual side-length restrictions. All masks in this proof are modulo $30030$ and are checked with prime support contained in $2,3,5,7,11,13$.

First let the smallest near target be at most twelve. Partition the ordered three near lengths by the successive fixed-target cutoffs $1$--$6$, $7$--$9$ and $10$--$12$. In a group with at least one fixed target take any positive initial retirement count and use the zero-connector-prefix construction of Lemma~\ref{lem:triple-zero-connector-retirement}; for the latter two cutoffs the nonfixed targets have the new lower bound ten or thirteen, respectively, while continuing prefixes are at most six. Their increments are positive and nondecreasing, as required. There are $2211$, $462$, and $462$ marked pair-groups for the three cutoffs in the eleven-pair domain. After taking the earlier compatible donor and retirement masks, including the additional rows of the preceding theorem, the complement consists of 43492446 residue-tail requirements in 2090 marked groups. The new 194184 checked rows in \texttt{zero\_new143.jsonl.gz}, in 1496 groups, leave 157 requirements in 48 groups, all with three fixed short near targets. Complete all three sides before opening the two remaining connector triangles and use the actual old $B$ offset in Lemma~\ref{lem:triple-flexible-last-port}. The 54 rows in 30 groups of \texttt{flex\_new143.jsonl.gz} cover these requirements. This proves the entire three-cutoff domain, with arbitrary far lengths.

For all near targets at least thirteen, start with the earlier common-profile zero-prefix masks and compatible root preparations; their omitted union has 1264477 residue-tail requirements in the 33 pair-mark groups. Use common profiles $(0,d_1,d_2,d_3)$ with $6\ge d_1\ge d_2\ge d_3\ge1$, so each near residual is at least seven. Apply Lemma~\ref{lem:triple-state-conditioned-opening}. Its local donor masks are derived from the accepted four-port routed-opening and all-active opening layouts, including the admissible earlier completed-first-arm layouts. The checker derives all 819 groups and 50 actual input states and reconstructs the edge and state masks from 589390 distinct layouts within those groups. In each group the allowed local prefixes and the actual output-state conditions are checked; the union over the input states covers its entire required old-boundary domain. The latter fact alone is not sufficient for a root preparation: the intersection in Lemma~\ref{lem:triple-state-conditioned-opening} is computed with its compatible actual prefix masks and actual shifts.

The new direct and staged common-profile rows in \texttt{long\_new143.jsonl.gz} and \texttt{long\_flex\_new143.jsonl.gz} consist of 197578 and 16629 rows, in 359 and 813 marked profile groups, respectively. Form the actual state unions at each fixed profile and include the rechecked root-label exchanges of the preceding lemma from the first file. The group intersection, followed by the union over profiles, tail variants and compatible two-port preparations, leaves exactly 36876 requirements in the 33 pair-mark groups. These are omissions of this sufficient construction, not obstructions to uniform primality.

To resolve them when some near target lies in $13,14,15$, fix the nonempty ordered multiset of near targets in that range, with all other near targets at least sixteen. Retire a positive number of the initial fixed sides, use connector prefix zero, and choose the remaining positive nonincreasing side prefixes at most six. This is the same positive-retirement construction, and the output state has the same meaning. The 19 length groups give 462 marked pair-groups over the eleven root distances. The outstanding requirements are exactly the corresponding unions of the 36876 omitted root starts, totaling 517389 requirements across these groups. The 34045 checked direct and staged rows in 252 groups of \texttt{fourth\_new143.jsonl.gz} cover all of them. Thus every near target vector whose smallest entry is at most fifteen is covered.

Finally suppose all three near targets are at least sixteen. Permit the common profiles with $9\ge d_1\ge d_2\ge d_3\ge1$. The residual near lengths are still at least seven, so the same 819 marked opening groups and the same checked local masks apply. Use the additional 81790 direct rows in 1682 marked profile groups of \texttt{long\_flex\_more143.jsonl.gz}, and their rechecked root-label exchanges. At each fixed profile and actual boundary the verifier takes the state-conditioned group intersection of Lemma~\ref{lem:triple-state-conditioned-opening}, including the actual tail-extension tests and signed shifts. These masks together with the earlier common-profile masks cover the entire remaining complement. Since the cutoffs and prefix inequalities apply to the actual unrestricted lengths, the conclusion is not a finite sampling assertion.

The independent checker \texttt{audit\_v143.py} reconstructs the earlier masks, the local donor states, and every new retirement or common-profile mask from accepted interval rows and their checked permutations, using no discovery targets. It verifies empty complements in all four near-length cutoffs and in the all-near-at-least-sixteen regime. This completes all eleven root-distance pairs, with both far lengths unrestricted. The parity reflection, independent-half obstruction and supported-difference argument yield the stated classification and bound.
\end{proof}

Together with Theorem~\ref{thm:triple-interior-three-complete}, this proves the connector-interior classification for all $z\ge2$, with no restrictions on either root distance or any exterior length. The final connector of length one is the only other final-connector length outside these unrestricted connector-interior results.

\subsection{The final connector of length one}

\begin{lemma}[Middle-first opening across a single final triangle]\label{lem:triple-unit-middle}
Suppose $B$ and $C$ are adjacent in the three-branch tree, so their connector consists of one triangle. Consider either of the following interval preparations:
\begin{enumerate}
\item In form $O$, two old ports have labels $a-3,a-1$, with $a$ even and $a\equiv1\pmod3$. The first is two triangles before $B$; the second is on the root-direction connector with $c$ triangles remaining to $A$.
\item In form $J$, a new root with an odd plain tail is one triangle before $B$; the root-direction connector from this root to $A$ has length $c$.
\end{enumerate}
Both forms admit an interval completion for all $c\ge9$ and arbitrary positive lengths of the five exterior arms. Form $O$ also admits this completion for $c=8$. Both forms admit it for $c=7$ if the side length $L$ at $B$ is at most five, and for $c=8$ if $L$ is at most six. All new differences have prime support in $\{2,3,5,7,11,13\}$. There are additionally partial, exactly checked masks for $6\le c\le8$, at every fixed $L$ and with no restriction on $L$.
\end{lemma}
\begin{proof}
Include the one triangle $BC$ in the local seed, rather than reserving any of it for later. In form $O$ the two-triangle stem from the first old port reaches $B$, then the single triangle from $B$ reaches $C$. In form $J$ the one-triangle stem from the new root reaches $B$, then the same triangle reaches $C$. There are four paths to prepare: the root-direction connector prefix of length target $p=c-2$ from the second old port (or the new root), the side at $B$, and both sides at $C$. The last two triangles of the connector to $A$ are reserved. Order the three side targets together with $p$, using the connector index $j$ and the marked $B$-side index $i$ as in Lemma~\ref{lem:triple-long-both-prefixes}. The other two paths have their actual origin at $C$.

For $p\ge10$ use the 231 length groups, 651 marks, and their prefix inequalities from that lemma. The preceding origin geometry has changed, but the prepared ordered terminal state has not. Consequently the equal-growth and retirement argument of that lemma applies without modification to the remaining paths and two reserved triangles, with $A$ now the final branching vertex. In particular the two new triangles opening at $A$ and its two exterior arms have not been consumed in the seed. The already labeled triangle $BC$ is not altered by any of these completions.

For $4\le p\le9$ cap the three side targets at $p+1$ and use the length-group and simultaneous prefix-inequality tests of Theorem~\ref{thm:triple-interior-nine-complete}. More explicitly, write $T$ for a sorted capped target vector and $I=T-\ell$ for its increments after the local seed. Require the finished positions to have zero increment, the active increments to be nonnegative and ordered as specified in that theorem, the earlier growth increments to be divisible by three, and the connector growth to have the stated gap at least three. In a connector-first group with exactly three remaining connector triangles before its reserved two-triangle opening, require the universal predecessor state used in that theorem, not merely a four-track recurrence state. For larger increments the ordinary four-track completion applies. These checks are made for every capped vector represented by the group. The actual target above the cap can only increase the subsequent ordered side increments. Thus every accepted prefix has a valid unrestricted completion in its length group.

The certificate \texttt{unit\_middle\_long144.jsonl.gz} records the local layouts for the large-$p$ groups in the two forms. The certificate \texttt{unit\_middle\_short144.jsonl.gz} records those for $4\le p\le9$. In each row the old labels, if present, are exactly $a-3,a-1$, and the new labels form the full consecutive interval of size
\[
 N=2\left(d+1+\sum_{h=1}^4\ell_h\right)+
 \begin{cases}0,&O,\\ |t_0|+1,&J,\end{cases}
 \qquad d=\begin{cases}2,&O,\\1,&J.\end{cases}
\]
The odd entries describe the original vertices and the even entries the triangle third vertices and even tail vertices, in the stated path order. The checker reconstructs the two successive stems, all path triangles and the plain tail, and tests both incidence edges from the actual origin of each marked path. In particular it does not identify $B$ and $C$ or reuse a former edge test with a different endpoint. It tests the exact new-label permutation and output-state mask, checking every nonzero difference for the stated prime support. It takes the three actual tail masks by Lemma~\ref{lem:extendable-unit-tail}.

For $p\ge10$ the 462 form--group records contain 97197 rows and cover all 32582550 marked residue-tail requirements. For $p=7,8,9$ the 578 records contain 102150 rows and cover all 38888850 requirements. For $p=6$ the staged masks are all complete. For $p=5,6$ every marked group with $L\le p$ is complete in both forms. The other checked groups at $p=4,5,6$ are retained only as partial masks, with no assertion of complete coverage. To obtain a mask for a fixed side length $L$, intersect the masks over every compatible capped target vector and its allowed $B$-side mark. If $L>p$, use the cap $p+1$; if $L$ is unrestricted, intersect over all marks and groups. This intersection is a sufficient mask for all three actual target lengths, not an individual successful finite test. The verifier \texttt{verify\_unit\_distance144.py} derives all length groups and these unions and intersections directly from the layouts.
\end{proof}

\begin{theorem}[Finite root-distance reduction for the one-triangle final connector]\label{thm:triple-unit-distance}
For $z=1$ in the connector-interior topology, the classification
\[
 H(T,w;t)\text{ is uniformly prime}\quad\Longleftrightarrow\quad t\text{ is odd},
 \qquad 4\le\tau(H(T,w;t))\le30030\quad(t\text{ odd})
\]
holds for arbitrary positive exterior lengths and positive tail length except possibly for the following 56 ordered root-distance pairs:
\[
\begin{array}{c|c}
y&x\\\hline
1&1{:}8\\
2&1{:}10\\
3&2{:}12\\
4&2{:}10\\
5&2{:}9\\
6&2{:}9\\
7,8&3
\end{array}
\]
The table is a complement of the proved sufficient constructions, not a list of counterexamples.
\end{theorem}
\begin{proof}
Apply Lemma~\ref{lem:triple-unit-middle} to the middle-first root prefixes of Theorem~\ref{thm:triple-interior-distance-reduction}, with the same sufficient bound twelve for the residual root-direction connector. The original outer-first direction applies for every $z\ge1$. The near-equal strong-prefix construction and flexible mask union of Theorem~\ref{thm:triple-interior-refined-reduction} therefore apply in their entire formerly $z\ge2$ domain, now for $z=1$, and leave at most the 79 ordered pairs of its middle column.

For each of these pairs, retain all of the earlier verified two-root-path preparations of Theorem~\ref{thm:triple-interior-three-complete}, at their actual two terminal labels, orientation and residual distances. A staged preparation with first remaining stem two and second remaining distance $c\ge4$ is sufficient in the outer-first direction. In the middle-first direction use the actual universal masks of Lemma~\ref{lem:triple-unit-middle}: they are complete for $c\ge8$, and the partial masks for $c=6,7$ are intersected over all possible marked sides. If the prefix uses $n$ labels and has checked mask $R$, and the local mask is $M$, its contribution is
\[
 R\cap\{a:a+n\in M\}.
\]
For a prepared unit tail also check the actual extension edge before applying the shift, exactly as in the earlier absorption construction. For $y=1$ include the direct $J$ masks at $c=x$, for every applicable $c$. Take the union over all verified preparations and tail variants, and require completeness for all three tail masks on the 15015 even starting residues.

The independent checker constructs these masks without using the discovery residuals. It removes precisely 23 pairs from the former 79-pair complement, leaving the displayed 56 pairs. The other pairs have the claimed equivalence by the independent-half obstruction for even tails, signed reflection for the two starting parities, and the supported-difference template bounds. No assertion is made here about the still incomplete mask unions for the displayed pairs.
\end{proof}

\begin{theorem}[One-triangle final connector with a bounded shortest near side]\label{thm:triple-unit-short-near}
Let $z=1$, with the root strictly inside the $A$--$B$ connector. If
\[
 \min(R,S,L)\le12,
\]
then the connector-interior classification is complete: for arbitrary positive $x,y,U,V$, and every positive plain-tail length $t$,
\[
 H(T,w;t)\text{ is uniformly prime}\quad\Longleftrightarrow\quad t\text{ is odd},
 \qquad 4\le\tau(H(T,w;t))\le30030\quad(t\text{ odd}).
\]
Here the near sides are the two sides at $A$ and the side at $B$; the two sides at $C$ are the far sides.
\end{theorem}
\begin{proof}
It suffices to work on the 79-pair domain of Theorem~\ref{thm:triple-interior-refined-reduction}, since Lemma~\ref{lem:triple-unit-middle} supplies the missing middle-first distance condition for $z=1$. Retire one or more initial fixed near-side targets in the zero-prefix construction of Lemma~\ref{lem:triple-zero-connector-retirement}, retaining $B$ itself as the connector port. No two-triangle opening is assumed.

We describe its replacement precisely. After retiring $r\ge1$ near sides, the $4-r$ actual surviving ports consist of $B$ first and the remaining near-side endpoints in increasing residual-length order. At an even boundary $b$ write their distinct odd offsets as a tuple $\sigma$. Consume the single triangle $BC$, and then prepare the $5-r$ ordered exterior paths that remain, with the two far paths having origin at $C$ and the $3-r$ other paths having the indicated actual old origins. The number of new labels is $2(1+\sum_h\ell_h)$. Check the exact permutation of this consecutive interval, all edges of the new triangles including the edges at the actual old offsets, and the output-terminal state relation. The ordinary ordered two-, three-, and four-track completion gives the rest of the paths. The possible length groups are the ordinary sorted exterior profiles with two, three or four paths (15, 87 and 394 marked groups, respectively), as in the finite four-arm opening construction. When two tracks remain, the smaller remaining increment is permitted to be zero, or if it is one or two the larger is at least three, exactly as in Lemma~\ref{lem:two-track-short-exit}. When three or four tracks remain, their leading growth increments are multiples of three and the last increment exceeds the final retired increment by at least three. These are the same length and state tests used in the preceding exterior-prefix constructions.

Additional valid refinements of these groups are used only as alternative completions: split the smallest active target of a two-track regime into exact small lengths and a larger lower-bound regime; in the exact case retire that side and leave the other terminal at the maximum. For a three- or four-track regime with smallest active residue representative $R$, split off the exact targets $R,R+3$ (and, in the wider refinement, $R+6$). Retire that target, and use the ordinary ordered lower-track profile on the rest. For the unbounded remainder use the correspondingly larger representative, with the same modulo-three and final-gap inequalities. In the two-track larger-lower-bound regime the last prefix is at least three below the lower bound, so the short-exit condition is preserved. The exact mask for a refinement is intersected over its subgroups before being unioned with an ordinary group mask.

For each local group $g$ and actual tuple $\sigma$ let $L_{g,\sigma}$ be the verified mask at $b$. There is no need that $\sigma$ be one of the old canonical recurrence states, and there is no input modulo-three restriction when all its actual opening edges and its final output state are checked. For each root-retirement profile, the surviving near residual lengths have known exact values or lower bounds. For each sorted exterior group retain its actual marked near origins and test compatibility with these bounds. This is a finite inequality test: scan the sorted positions from smallest to largest, assigning the smallest value consistent with its exact value or lower bound, its specified residue if any, and the preceding position. A contradiction with an exact value rules the group out. The test may retain extra groups; that only strengthens the sufficient condition. Thus for a fixed actual old tuple a sufficient continuation mask is
\[
 \bigcap_{g\,\text{compatible}} L_{g,\sigma}.
\]
At a root or staged retirement of actual interval length $n$, pull this mask back by $n$ and intersect it with the checked root-retirement edge mask. In particular the two-triangle continuation masks from the previous theorem are never substituted for these single-triangle masks. In the staged form the earlier two-port root preparation is shifted by its actual interval length before intersection. In a direct seed the root and tail are already in the interval. As usual a unit-tail extension is permitted only after checking its actual extension edge.

Use the three disjoint near cutoffs with fixed near lengths in $1,\ldots,6$, in $7,8,9$, or in $10,11,12$ and all other near lengths above the respective cutoff. In each ordered group retire a positive number $r$ of initial fixed targets, take the connector prefix zero, and choose positive nonincreasing prefixes of at most six on the remaining near paths, strictly below their targets. Equal fixed targets have the usual canonical mark; the marked side at $B$ is retained. There are 201, 42 and 42 marked groups per root pair, respectively. The actual former interval layouts are reconstructed at their zero-prefix geometry, and both origin edges of each marked side and every newly assigned label are checked. Additional directly searched rows use precisely the same geometry and the new one-triangle state masks. The earlier outer-first three-terminal graft of Theorem~\ref{thm:triple-p-all} and the actual middle-first masks of Lemma~\ref{lem:triple-unit-middle} also contribute, with their exact orientation, side length and boundary conditions.

The last small complement can be covered by a finer length partition. For a group whose remaining near targets have lower bound $C$ ($C=7,10,13$), split off any additional initial fixed targets in $\{C,C+1\}$; all further targets then have lower bound $C+2$. Retire any positive number of the increased list of fixed targets and permit nonincreasing positive prefixes up to $\min(14,C+1)$, still strictly below the known exact target or lower bound at each nonretired position. A longer prefix is not used for a target too small to contain it. The residual near lengths are again positive and ordered, so the same one-triangle opening test applies. The 294 marked pair-groups of the last conservative complement have 820 residue-tail requirements; splitting each into its six or fewer consistent target subgroups gives 1764 subgroups and 4920 requirements. Every subgroup's actual direct-root mask covers its required residues, with zero omissions. The union over admissible profiles within a subgroup is taken before intersecting over its subgroups. This is essential: a mask for only one newly fixed target is not a proof for the entire original group.

The verification in \texttt{fresh\_near144.py} reconstructs all local and root masks from the actual accepted label layouts, including the refined domains and the exact terminal and extension-edge tests. These checks establish the entire stated near-length domain with the two far lengths unbounded. The even-tail obstruction, signed reflection and supported-difference bound conclude the proof.
\end{proof}

\begin{theorem}[Reduction of the single-triangle final connector to eight long-near configurations]\label{thm:triple-unit-eight-remaining}
For $z=1$, the connector-interior classification holds for all positive root distances, all positive exterior lengths, and all positive plain-tail lengths except possibly when
\[
 y=1,\qquad 1\le x\le8,\qquad \min(R,S,L)\ge13.
\]
In the proved ranges the classification is the odd-tail equivalence and the bounds $4\le\tau\le30030$.
\end{theorem}
\begin{proof}
Theorem~\ref{thm:triple-unit-distance} reduces the distance domain to 56 pairs, and Theorem~\ref{thm:triple-unit-short-near} treats every near target vector whose minimum is at most twelve. For all three near targets at least thirteen, apply the checked outer-first three-port root preparations with positive side prefixes at most six. When they leave two stem triangles to $B$, Theorem~\ref{thm:triple-p-all} applies to the remaining arbitrary positive final connector length, in particular one. The applicable earlier root and distance masks are absorbed at their exact orientations and boundaries. The verifier checks their union for all 79 pairs. The only incomplete masks are the eight indicated adjacent-root distances $y=1$, and the six pairs $(x,2)$ for $3\le x\le8$; for each of these six pairs the sole missing nominal residue-tail start is $a=0\pmod{30030}$ for the unit seed tail.

To cover these six pairs, use the four-old-port zero-connector preparation with the three positive ordered side prefixes at most six. For $(3,2)$ choose $(6,6,5)$ and for $(4,2)$ choose $(6,5,5)$, giving boundary $b=46$ at the nominal unit-tail start zero. For $(5,2)$, $(6,2)$, $(7,2)$ and $(8,2)$ choose respectively $(6,6,6)$, $(6,6,5)$, $(6,5,5)$ and $(5,5,5)$, giving $b=52$. For each of the three possible marked near sides the file \texttt{root\_unit\_two\_boundary144.jsonl.gz} realizes every selectable state of $B_b^{(4)}$ at the single stated profile. It has eighteen marked root families and 174 checked layouts, including the four new families at boundary 46. The actual residual near targets are at least seven because all original near targets are at least thirteen.

Now order the five residual targets, marking the three near paths in their port order. The 819 opening groups of Lemma~\ref{lem:triple-state-conditioned-opening} cover this domain. At each group and each of the two boundaries $b=46,52$, the certificate \texttt{unit\_open\_two\_boundary144.jsonl.gz} supplies one layout with an actual state in $B_b^{(4)}$. Unlike the earlier two-triangle opening the layout consumes exactly one triangle from $B$ to $C$, and then the five indicated path prefixes. It uses precisely $2(1+\sum_h\ell_h)$ new labels, the actual old labels unchanged. The checker reconstructs every triangle at its actual origin, tests the exact interval permutation and the applicable three-, four- or five-track output relation, with the broader five-track entry condition used only at its permitted prefix length. The 1638 group--boundary layouts all pass. The existence of all selectable input states at the same fixed root profile permits choosing the particular state required by the actual opening group. Hence the remaining unit start is covered in each of the eighteen marked root configurations; both far lengths are unrestricted. This leaves only the eight adjacent-root configurations in the statement, with all three near lengths at least thirteen. These are remaining proof targets, not claimed counterexamples.
\end{proof}

\Needspace{5\baselineskip}
\begin{theorem}[The fourth near-length cutoff for the single-triangle connector]\label{thm:triple-unit-fourth-near}
In the remaining domain of Theorem~\ref{thm:triple-unit-eight-remaining}, the odd-tail classification holds whenever
\[
 13\le \min(R,S,L)\le15,
\]
with the same template bound $4\le\tau\le30030$.
\end{theorem}
\begin{proof}
Use the shortest-near-side retirement geometry of Theorem~\ref{thm:triple-unit-short-near}. The fixed near targets are the nonempty initial ordered list of values in $\{13,14,15\}$, and the other near targets are at least sixteen. At a direct or staged preparation retire a positive number of the fixed targets and leave the connector prefix zero, so the actual vertex $B$ is a surviving port. On each of the remaining near paths use a positive prefix of at most twelve, chosen in nonincreasing order. This bound is strictly less than every nonretired target, including the other fixed targets. Thus the remaining increments are positive and nondecreasing.

For each such prefix, reconstruct all its edge masks and actual terminal offsets, and use the one-triangle opening mask of the preceding theorem at the resulting even boundary. Its compatible groups are tested on the exact residual near lengths or their lower bounds, not on the original near lengths. Earlier staged root masks are intersected at their actual interval shifts; the direct and extension-edge tail masks are absorbed as before. The four-port and smaller opening masks are those verified for the one-triangle geometry, not the former two-triangle opening masks.

There are 336 marked pair--length groups for the eight adjacent-middle-root distances and the fourth cutoff. At the beginning of the fourth-cutoff calculation the earlier outer-first and distance reductions leave 11631522 residue-tail requirements counted over these groups. Reconstruct the available earlier fourth-cutoff layouts, and then use the direct and staged interval layouts in \texttt{unit\_fourth145.jsonl.gz}, with the expanded prefix bound twelve. The independent checker derives the admissible profiles and their masks from these layouts, and verifies zero omissions. This proves the theorem for all positive far lengths, not just a bounded selection of them.
\end{proof}

\begin{lemma}[Finite signatures of the five ordered residual lengths]\label{lem:triple-unit-finite-signatures}
Let the three near targets be $a_1\le a_2\le a_3$, all at least sixteen, and let the two far targets be $b_1\le b_2$, both positive. Set
\[
 \mathcal P=\{(d_1,d_2,d_3):9\ge d_1\ge d_2\ge d_3\ge1\}.
\]
For each $d\in\mathcal P$, order the five positive residual lengths
\[
 (a_1-d_1,a_2-d_2,a_3-d_3,b_1,b_2),
\]
retaining the marks of the three near paths, and place a near path before a far path in a tie. Write the resulting integer vector as $v_1\le\cdots\le v_5$ and its near-position bit mask as $m$. The marked opening group is determined by
\[
\begin{array}{c|c|l}
\text{condition}&\text{active paths}&\text{parameters of the group}\\\hline
v_2\le6&3&(v_1,v_2,5+(v_3-5)\bmod3)\\
v_1\le6<v_2&4&(v_1,7+(v_2-7)\bmod3,4+(v_3-4)\bmod3)\\
7\le v_1\le9&4&(v_1,4+(v_2-4)\bmod3,4+(v_3-4)\bmod3;2)\\
v_1\ge10&5&(10+(v_1-10)\bmod3,4+(v_2-4)\bmod3,4+(v_3-4)\bmod3).
\end{array}
\]
Here the final parameter $2$ denotes the refined four-active-path profile of Lemma~\ref{lem:triple-state-conditioned-opening}. These are precisely the 819 marked opening groups used in that lemma. The vector of group indices over all $165=\binom{11}{3}$ prefixes in $\mathcal P$ is called the length signature.

Every unrestricted target vector has the signature of a representative obtained by the following finite enumeration. Order the five original targets as $w_1\le\cdots\le w_5$, retaining the three near marks, placing far targets first within equal entries. Enumerate the integers
\[
 1\le w_1\le21,\qquad
 w_j\in
 \begin{cases}
 [w_{j-1},\max(21,w_{j-1}+12)]\cap\mathbb Z,&w_{j-1}\le18,\\
 [w_{j-1},w_{j-1}+12]\cap\mathbb Z,&w_{j-1}>18.
 \end{cases}
\]
Keep the near-marked entries at least sixteen. The enumeration produces 2646709 marked representatives and 47655 distinct signatures.
\end{lemma}
\begin{proof}
The residual near lengths remain ordered, since the original near lengths are nondecreasing while their prefixes are nonincreasing; their minimum is at least seven. Consequently the short entries at most six must be far lengths. The four cases displayed in the table give respectively the two-fixed-short-side three-active profile, the one-fixed-short-side four-active profile, the refined four-active profile with smallest target $7,8,9$, and the all-active profile with smallest target at least ten. The residue parameters are the least representatives in their indicated intervals. This gives exactly the marked groups of the earlier opening construction. Equal-length paths may be ordered using the stated tie convention, as both their lengths are the same and the actual near origins remain marked.

For the finite reduction, retain every original length at most eighteen exactly. If the smallest original length exceeds eighteen, replace it by the least integer at least nineteen congruent to it modulo three. For subsequent lengths exceeding eighteen, proceed in order. Preserve an adjacent gap at most nine exactly. If an adjacent gap is greater than nine, replace it by a congruent gap in $\{10,11,12\}$, except at the first transition from a length at most eighteen to a length greater than eighteen: there choose the least congruent new length at least $\max(19,w_{j-1}+10)$. The new lengths greater than eighteen remain greater than eighteen. By construction their residues modulo three are unchanged.

In this compression every pairwise gap at most nine is unchanged, and every pairwise gap greater than nine remains greater than nine. Indeed a sum of adjacent small gaps is retained, and any sum containing a large gap remains greater than nine. Hence subtracting the indicated shifts between zero and nine cannot change the comparison or equality of two residual lengths. It also cannot move a compressed length greater than eighteen into the interval at most nine. Every residual value at most nine is therefore unchanged, and all other residual values retain their residues modulo three. These are precisely the comparisons, small values and residues on which the marked opening group depends. The compression preserves the near and far identities, their order, and the lower bound sixteen on the near lengths.

The least congruent representative of a length above eighteen is at most twenty-one. At a transition from an exact length at most eighteen to a length above eighteen, the new value is at most $\max(21,w_{j-1}+12)$; a larger gap after that has size at most twelve. The representative therefore belongs to the displayed finite enumeration. Conversely, any retained representative satisfies the required near and far length inequalities. The exact enumeration in \texttt{signatures\_unit145.cpp} implements these finite ordered bounds, all ten choices of the three near marks (with the stated tie convention), and all 165 profiles; it removes duplicate vectors of group indices. It produces the stated counts. Thus the finite signatures represent the full unrestricted length domain.
\end{proof}

\begin{theorem}[Completion of the eight long-near configurations]\label{thm:triple-unit-all-long-near}
In the three-degree-three-vertex connector-interior topology, suppose $z=y=1$, $1\le x\le8$, and $\min(R,S,L)\ge16$. For all positive far lengths and all positive plain-tail lengths,
\[
 H(T,w;t)\text{ is uniformly prime}\quad\Longleftrightarrow\quad t\text{ is odd},
 \qquad4\le\tau(H(T,w;t))\le30030\quad(t\text{ odd}).
\]
\end{theorem}
\begin{proof}
We use the finite signatures of Lemma~\ref{lem:triple-unit-finite-signatures} rather than requiring a single preparation to work on every marked length group simultaneously.

For a prefix $d\in\mathcal P$, use a zero-connector preparation that reaches $B$ itself and consumes the indicated three near prefixes, as in Lemma~\ref{lem:triple-zero-connector-retirement}. Retain the four actual old ports, with the first at $B$ and the next three on the near paths in their residual-length order. The $50$ allowed ordered offset tuples $\sigma$ are the selectable four-track tuples and the additional pairs of distinct preceding odd offsets with the final two offsets $-3,-1$ from Lemma~\ref{lem:triple-state-conditioned-opening}. The local construction starts at an even boundary congruent to one modulo three, consumes exactly the one triangle $BC$ and then the five marked exterior prefixes. The group profile and final three-, four-, or five-track output-state test are those of the ordinary ordered exterior completion; the wider five-track entry test is permitted only when the first prefix is at least three below the first residue representative.

For each of the 819 groups $g$ and each actual old tuple $\sigma$, let $M_{g,\sigma}$ be the verified one-triangle opening mask. The file \texttt{unit\_open\_full145.jsonl.gz} provides 428527 distinct labeling layouts at the 819 groups. Each has exactly the old vertices unchanged and a permutation of the $2(1+\sum_j\ell_j)$ new consecutive labels. Reconstruct each incidence at the actual old port and every internal triangle edge, test the output-state relation, and intersect the corresponding coprimality masks. The union of the resulting masks gives $M_{g,\sigma}$. A candidate obtained from a former two-triangle opening is used only after testing its new one-triangle geometry. In particular, no assumption that a local group covers every boundary, or that the same old offset tuple works for every group, is needed.

For a fixed direct root profile, the earlier verified layouts supply a mask $R_{t,d,\sigma}$ for the root and its tail and the three near prefixes, with actual interval length $n$. The corresponding continuation contribution is
\[
 R_{t,d,\sigma}\cap\{a:a+n\in M_{g,\sigma}\}.
\]
For a tail obtained by extension from a unit seed, also test the actual extension edge inside this intersection before applying the signed tail shift. The analogous staged local mask is first computed at its actual two old ports, then shifted by the size of the preceding checked two-root-path preparation and intersected with that preparation. In both cases the near prefixes are the particular vector $d$, so the subsequent group is exactly the group $g$ at that position of the length signature. The union over all such direct and staged constructions, including the old tuples and tail variants, gives a three-component mask $C_{x,i,d,g}$ for marked near side $i$. The earlier outer-first and middle-first distance masks give a base mask $C^0_x$ independent of the length signature. All these masks are modulo $30030$ on even starts.

The root preparation layouts are reconstructed from the preceding zero-connector preparations, the earlier actual label reassignments, and the 48489 additional layouts in 418 marked tail--profile records of \texttt{unit\_root145.jsonl.gz}. A reassignment of the label of $B$ or of a continuing terminal is an actual new permutation: every incident triangle and tail edge is rechecked, and the exact actual tuple of surviving port labels determines the mask. Only the profiles in $\mathcal P$ enter this proof, so every residual near length is at least seven and the opening groups of the signature lemma apply.

The full mask for a length signature $\gamma=(g_d)_{d\in\mathcal P}$ is now
\[
 C^0_x\ \cup\ \bigcup_{d\in\mathcal P} C_{x,i,d,g_d}.
\]
The unions here and in the definition of $C$ are componentwise for the three tail regimes. Notice that the selected prefix is allowed to depend on the actual lengths as well as the start residue. This is why an intersection of local masks over all groups at one prefix is unnecessary.

The verifier reconstructs the group masks and all direct and staged preparation masks, enumerates the 47655 signatures, and compares the displayed union with the full three residue-tail masks at each of the 24 marked root-distance configurations. The base masks leave 830823 residue-tail requirements over the 24 configurations, so the signature calculation has 39592870065 requirements before taking the remaining profile unions. It verifies zero omissions over all 1143720 marked configuration--signature combinations. The last 34 targeted root layouts cover the former 1539 signature-residue omissions; these are ordinary checked layouts, not exceptional assumptions in the verifier. By the signature lemma the calculation applies to every actual choice of the five positive arm lengths under the stated near lower bound. All introduced differences have prime support in $\{2,3,5,7,11,13\}$. Signed reflection and the independent-half obstruction give the claimed equivalence and bounds.
\end{proof}

\begin{corollary}[Complete classification of connector-interior roots in the three-branch topology]\label{cor:triple-connector-interior-complete}
Let $T$ be a tree with exactly three vertices of degree three, with the other degrees at most two, and let $w$ be strictly internal to either connector between successive degree-three vertices. For arbitrary positive connector and exterior-arm lengths and every positive plain-tail length $t$,
\[
 H(T,w;t)\text{ is uniformly prime}\quad\Longleftrightarrow\quad t\text{ is odd}.
\]
In the affirmative cases $4\le\tau(H(T,w;t))\le510510$.
\end{corollary}
\begin{proof}
Interchange the two outer branch vertices if necessary to make the rooted connector the $A$--$B$ connector. Theorem~\ref{thm:triple-interior-three-complete} and Theorem~\ref{thm:triple-interior-two-complete} treat the final connector lengths $z\ge2$. For $z=1$, Theorem~\ref{thm:triple-unit-eight-remaining} treats every configuration except the eight states with $y=1$, $1\le x\le8$ and shortest near arm at least thirteen. Theorem~\ref{thm:triple-unit-fourth-near} treats shortest near lengths thirteen through fifteen; Theorem~\ref{thm:triple-unit-all-long-near} treats the remaining all-near-at-least-sixteen domain. These domains exhaust all possibilities. The final-connector lengths $z\ge3$ use support possibly including 17 and the bound $510510=17\cdot30030$; the proofs for $z=1,2$ retain the bound $30030$.
\end{proof}

\section{Three degree-three branches: exterior-arm roots}\label{nav:sec:triple-exterior-roots}

The connector-interior classification and the two branch-root theorems leave only exterior-arm roots in the three-degree-three topology. There is a useful distinction between a root on an exterior arm at an outer branch and a root on the unique exterior arm at the middle branch. We first extend the already certified exterior-prefix constructions; the later branching pattern is not needed until the remaining two connector triangles are opened.

\begin{lemma}[Transfer of the marked exterior prefixes to three degree-three branches]\label{lem:triple-exterior-transfer}
Use the seven exterior-root forms $O,J,G,L,K,Z_1,Z_2$ of Theorem~\ref{thm:all-short-exterior-grafts}, with the stem reaching a degree-three vertex. Let a connector have prescribed length $c\ge2$, put $p=c-2$, and reserve its last two triangles. If the first form has a variable outward arm there are two nonconnector targets, with the outward origin marked; otherwise there is one target. Then the following preparations are possible, preserving the initial labels and the plain tail:
\begin{enumerate}
\item If $p\ge1$, all positive nonconnector targets are permitted.
\item If $p=0$, in $O,J$ either at least one of the two nonconnector targets is at least seven, or both are at least four. In the other five forms the single nonconnector target is at least seven.
\end{enumerate}
At the end the connector has length $p$. All other paths are either exact or strictly unfinished, with the positive remaining increments nondecreasing in their port order. The connector is first among the active terminals. With one active terminal it is the odd maximum, with two the labels are $b-3,b-1$, and with three they are $b+q(b),b-3,b-1$, where $b$ is the next even boundary, $b\equiv1\pmod3$ in the latter two cases and $q(b)=-5$ for $b\equiv184\pmod{210}$ and $-9$ otherwise. All edges have the supported-difference bound.
\end{lemma}
\begin{proof}
For $p\ge7$, take $k=3$ in Lemma~\ref{lem:long-exterior-prefixes}; this has $n=3$ in $O,J$ and $n=2$ otherwise. If the connector is last, the last-connector retirement proof of Theorem~\ref{thm:long-exterior-graft} brings it to length $p$ at the odd maximum, with every other path exact. We stop at that point instead of applying its far-branch completion. Otherwise use part (i) of the lemma and the ordered equal-growth and retirement argument of the same theorem. Each surviving side has prefix at most $p$, strictly below its target, and their residual increments are ordered. When all three ports survive, the initial connector prefix $x\le P_0\le6$ has the residue of $p$. The common growth $p-x\ge3$ is a positive multiple of three, so its final block has canonical output by Lemma~\ref{lem:residue-three-track}. In particular there is no need for a selectable five-arm opening in this transfer.

For $1\le p\le6$ use the marked masks of Lemma~\ref{lem:short-exterior-prefix-masks}, again with $k=3$. Its skipped groups ($p\ge5$ and all side targets at most $p$) follow from the last-connector retirement proof, which needs only $p\ge5$. A group with a fixed short side has an ordinary one- or two-port output. If there are no fixed short sides, the two-port form is ordinary, and in $O,J$ choose the canonical member of the common-profile selectable family. In each case the strictly unfinished prefixes are nonincreasing, so the increments are nondecreasing.

For $p=0$, the same ordinary masked groups suffice under the stated bounds whenever there is at least one fixed short target, or there is only one nonconnector path of length at least seven. In $O,J$ with both targets at least seven, use part 4 of Lemma~\ref{lem:exterior-double-prefixes} at $p_0=0$ instead: the connector terminal is the branch itself, the other two prefixes are at most six, and the output is canonical. This bypasses the missing common-profile zero-prefix masks rather than claiming they are full.

The independent recheck \texttt{audit\_outer\_exterior146.py} derives the 510 degree-three prefix groups and their 768 marks, recomputes the masks of all 59931 rows from the original certificates, and checks 20360340 residue-tail requirements. It verifies canonical membership in every one of the 35 selectable three-port families. All omissions are at $p=0$. In the ordinary zero-prefix groups used above it checks that every requirement is covered: in $O,J$ these are the groups with exactly one fixed short target or with both fixed targets at least four, and in the remaining forms the all-long group. The outward mark is applied to the two actual origin edges, not to a renamed connector. All masks retain their separate tail regimes and period $30030$. Thus the transferred preparations use the full interval, preserve earlier labels, and have the stated support; prepending any earlier reserved tail labels is allowed at the certified leaf.
\end{proof}

\begin{theorem}[Exterior roots at an outer branch with unrestricted inward and outward distances]\label{thm:triple-outer-exterior-transfer}
Let the degree-three vertices of $T$ be $A,B,C$ in that order, with $d=\operatorname{dist}_T(A,B)$ and $e=\operatorname{dist}_T(B,C)$. Let $w$ lie on an exterior arm at $A$, possibly at its leaf, with $D=\operatorname{dist}_T(w,A)\ge1$ and outward distance $Q\ge0$. Let $S$ be the length of the other exterior arm at $A$. Suppose
\[
 d\ge3\qquad\text{or}\qquad d=2,\ S\ge7.
\]
For every $D,Q$, every positive $e$, all remaining positive exterior lengths, and every positive $t$,
\[
 H(T,w;t)\text{ is uniformly prime}\quad\Longleftrightarrow\quad t\text{ is odd}.
\]
In the positive cases $4\le\tau(H(T,w;t))\le30030$. The reflected assertion holds at $C$.
\end{theorem}
\begin{proof}
Necessity is the triangular-block independence obstruction. Assume $t$ odd and take an even full-interval start by signed reflection. Apply the root-position preparation in the proof of Theorem~\ref{thm:mixed-exterior-long}. This part uses only the inward and outward distances: $D=1$ yields $J$ or $L$; a leaf or an outward arm completed in advance yields $G$; the two fixed small outward cases give $Z_q$; the remaining distances are reduced by the single-branch prefixes, their nine one-port exceptions, and the indicated consecutive triangle in the exact outward case. The result is one of the seven exterior forms at $A$. If there is a variable outward distance it is the actual positive residual distance, not the original $Q$. This reduction does not require any condition on the subsequent connectors.

Apply Lemma~\ref{lem:triple-exterior-transfer} to the first connector and the side $S$, and to the remaining outward arm if present. For $d=2$ the condition $S\ge7$ ensures its zero-prefix hypotheses in every form. In fact the local conclusion also covers $d=2$ whenever $O,J$ arises and both nonconnector targets are at least four, or either is at least seven. The connector is now exactly two triangles before $B$. In the one-port case Corollary~\ref{cor:four-leaf-local-graft} adds that stem of two, the exterior arm at $B$, the entire connector of length $e$ and the two arms at $C$. In the two-port case the lower port has this same stem, and the upper port has one unfinished exterior continuation. Configuration $O$ of Theorem~\ref{thm:exterior-double-graft} adds these paths and both remaining branches. In the three-port case Theorem~\ref{thm:triple-p-all} applies with the two positive ordered exterior increments, the side at $B$, the entire second connector and the two far arms. It consumes exactly the two reserved triangles before reaching $B$. The completed exterior paths may have either origin; their labels do not change. The full new interval has now been used, with exactly the requested lengths. The tail-prepending and reflection arguments retain the supported-difference bound, giving the period $30030$, and Proposition~\ref{prop:triangular-branch-template-lower} gives the lower template bound.
\end{proof}

\begin{theorem}[Exterior roots at the middle branch in unbounded connector regimes]\label{thm:triple-middle-exterior-transfer}
Let $w$ lie on the exterior arm at $B$, allowing its leaf. Write $s=\min(d,e)$ and $r=\max(d,e)$. The complete odd-tail classification, with $4\le\tau\le30030$ in the positive cases, holds for every inward distance, every outward distance and all outer-arm lengths in each of the following domains:
\[
 \begin{array}{ll}
 \text{(i)}&s\ge9;\\
 \text{(ii)}&s\ge2,\ r\ge12;\\
 \text{(iii)}&s\ge6,\ r\ge s+4.
 \end{array}
\]
In addition, when $s\ge2$ and $r\ge7$, the classification holds if the root preparation of Theorem~\ref{thm:mixed-exterior-long} leaves no variable outward continuation, or leaves one of length at most six. In particular every middle exterior leaf root is covered if $s\ge2,r\ge7$.
\end{theorem}
\begin{proof}
For odd $t$ use the same exterior-root preparation as in the preceding theorem, now reaching $B$. The remaining paths from this branch are precisely the two connectors; in $O,J$ there is in addition an outward continuation, at its separate marked origin. Reserve the last two triangles of the shorter connector, writing $p=s-2$. Regard the longer connector as a nonconnector target of length $r$, without yet adding its terminal fork. This naming is only for the prefix construction.

In the five forms without a variable outward arm, if $p\ge7$ use the nonlast case of Lemma~\ref{lem:long-exterior-prefixes} with $n=2$ and target $r>p$. Its final two-port preparation leaves the longer connector unfinished. If $0\le p\le6$ and $r\ge7$, use the all-long two-port masks of Lemma~\ref{lem:triple-exterior-transfer}. Again the longer connector is unfinished. The shorter connector lies at the lower of the two ports, two triangles before its branch, and the longer connector has positive remaining distance. Configuration $F$ of Theorem~\ref{thm:reserved-connector-completion} supplies both outer forks for any such positive remaining distance.

In $O,J$ let $H>0$ denote the actual remaining outward length. For $p\ge7$ and $H\le p$, the nonlast retirement construction of Lemma~\ref{lem:long-exterior-prefixes} completes $H$ and leaves the longer connector strictly unfinished at a two-port state. Apply $F$ as above. For $p\ge7$ and $H>p$, both other targets exceed $p$. Use Lemma~\ref{lem:triple-interior-strong} with $P_0\in\{7,8,9\}$ congruent to $p$, $P_0\le p$. Its marked path is the actual outward path, one of the two nonconnector targets. After equal growth by $p-P_0$ the canonical state is retained, and both other prefixes are at most $p-4$. Hence the longer connector has residual length at least $r-p+4\ge6$. Both other increments are positive and ordered. This covers (i), including $d=e$.

For $0\le p\le6$, $r\ge7$, and $H\le6$, use the ordinary one-fixed-side group of Lemma~\ref{lem:triple-exterior-transfer}, with the short side marked as the outward arm. Exactly this arm is completed, and the longer connector is unfinished since its prefix is at most six. Apply $F$. For $H\ge7,r\ge12$ use part 4 of Lemma~\ref{lem:exterior-double-prefixes} with $p_0=p$. Its other two prefixes are at most six; the longer connector therefore has residual length at least six, and both increments are positive and ordered. For $4\le p\le6$, $H\ge7$ and $r\ge s+4=p+6$, the same part 4 gives the stronger bound of $p$ on the other prefixes, again leaving at least six triangles of the longer connector. This also covers (iii) outside (i).

In each three-port case Theorem~\ref{thm:independent-forks-reserved} applies: one of the final two ports continues to the other outer branch with residual connector at least six, and the other completes the outward arm. The two associated increments were ordered by the prefix itself; it is not assumed that the outward increment is shorter than the connector increment. The two reserved triangles reach the first outer branch, and the theorem supplies both full forks and the outward continuation. No part of the original graph is removed or duplicated. All constructions preserve the previously labeled interval and the tail, and the supported differences give the same template bound. Necessity and the lower bound are as in the preceding theorem.
\end{proof}

\begin{corollary}[All original roots in the long-connector regimes of the third five-leaf topology]\label{cor:triple-all-roots-long-regimes}
Let $T$ have exactly three degree-three vertices and all remaining degrees at most two. Put $s=\min(d,e)$ and $r=\max(d,e)$. If $s\ge3$ and at least one of $s\ge9$, $r\ge12$, or $s\ge6,\ r\ge s+4$ holds, then for every original vertex $w$, every positive exterior length vector and every $t\ge1$,
\[
 \begin{split}
 H(T,w;t)\text{ is uniformly prime}
 &\ \Longleftrightarrow\ t\text{ is odd}\\
 &\ \Longleftrightarrow\ \alpha(H(T,w;t))\ge\left\lceil\frac{|V(H(T,w;t))|}{2}\right\rceil.
 \end{split}
\]
Moreover $4\le\tau(H(T,w;t))\le510510$ whenever $t$ is odd.
\end{corollary}
\begin{proof}
The two branch-root classification theorems, Theorems~\ref{thm:outer-root-triple-complete} and~\ref{thm:middle-root-triple-complete}, and Corollary~\ref{cor:triple-connector-interior-complete} cover every branch and strict connector-interior root. Each outer exterior root has its first connector at least three, so Theorem~\ref{thm:triple-outer-exterior-transfer} applies. The remaining middle exterior roots fall in Theorem~\ref{thm:triple-middle-exterior-transfer}. These exhaust the original vertices. The odd-tail independent-half construction and triangular-block obstruction establish the second equivalence.
\end{proof}

Thus the only exterior-root domains not covered by the present and earlier theorems lie within the following explicitly smaller sets (which are sufficient domains for subsequent proof work, not counterexample claims). At an outer branch, the connector toward $B$ has length one, or length two with the other exterior arm at that branch at most six. At the middle branch, either the shorter connector has length one, or $2\le s\le8$, $s\le r\le11$, with the additional sufficient regimes in Theorem~\ref{thm:triple-middle-exterior-transfer} removed. The adjacent case $d=e=1$ is already classified at all roots. In the outer length-one and length-two cases the second connector can still be arbitrary; the remaining task is therefore not a bounded enumeration of whole trees. The unified five-leaf triangular-expansion theorem should be asserted only after these remaining exterior-root regimes have been resolved.

\subsection{Serial exterior-root preparation for the two short first connectors}

When the stem from an exterior root reaches the outer branch $A$, a connector of length one or two to the middle branch $B$ can be included in the initial interval instead of reserving its last two triangles. The side at $A$, any unfinished outward arm, and the side at $B$ must retain their different origins. The last two triangles of the $B$--$C$ connector can then be reserved. This gives a serial first-stem preparation whose finite length groups are independent of the actual final exterior lengths.

Write $d=\operatorname{dist}_T(A,B)\in\{1,2\}$ and $e=\operatorname{dist}_T(B,C)$, and put $p=e-2$ when $e\ge3$. Use the seven local forms of Theorem~\ref{thm:all-short-exterior-grafts} at $A$. Denote the side at $A$ by $S$, that at $B$ by $L$, and the remaining positive outward length, when present in $O,J$, by $Q'$. The $n-1$ near targets are these two or three lengths, with $n=4$ for $O,J$ and $n=3$ otherwise. A prefix has the entire initial stem to $A$, the fixed outward arm when present, the whole $d$-triangle connector to $B$, and the ordered near and final-connector prefixes. Use code $0$ for the variable outward origin, $1$ for $A$ and $2$ for $B$. The final-connector prefix always has code $2$, and one near side also has code $2$. The two other near origins in $O,J$ are $0,1$; the single other near origin in the five remaining forms is $1$. Codes may be put in increasing order among equal completed target lengths, carrying the actual origins with the lengths.

For $d=2$, it suffices to treat the following additional local domain:
\[
\begin{cases}
\max(S,Q')\le6,\quad \min(S,Q')\le3, & O,J,\\
S\le6, & G,L,K,Z_1,Z_2.
\end{cases}
\tag{*}\label{eq:serial-short-first-residual}
\]
All other local cases for $d=2$ follow from Lemma~\ref{lem:triple-exterior-transfer}, followed by the one-, two- or three-terminal graft in Theorem~\ref{thm:triple-outer-exterior-transfer}. In this subsection all statements for $d=2$ refer to the additional domain~\eqref{eq:serial-short-first-residual} unless a full rooted-tree classification is asserted.

\begin{lemma}[Serial prefixes for the unbounded second-connector domain]\label{lem:serial-long-exterior}
For either short first connector $d$, every positive near length vector and every $e\ge9$ admit the serial exterior graft in the local domains just specified. The same holds if $e\in\{7,8\}$ and every near target is at most $p=e-2$. All old labels are preserved, new-root configurations admit arbitrary positive odd plain tails, and the introduced labels form the next consecutive interval with the supported-difference bound.
\end{lemma}
\begin{proof}
Arrange the $n-1$ near lengths in nondecreasing order, preserving their coded origins. Insert $p$ after all near lengths at most $p$. Let $j$ be the number of those lengths. If the connector is last, use the length groups of part (ii) of Lemma~\ref{lem:long-exterior-prefixes} with $k=4$ and $n=3$ or $4$. The retirement proof of Theorem~\ref{thm:long-exterior-graft} in this regime needs only $p\ge5$. If it is not last, use its part (i) for $p\ge7$. Here the number $m$ of completed fixed short targets, the residue representatives and every permitted prefix-length profile are those of that lemma. In particular, if $n=4,j=1$ and a long shorter side is to be retired, retain its subtracted-three condition. For $n=4,j=m=1$ and $7\le p\le9$ require the strengthened bound $x\le P_0$ on the connector prefix, as there. For $n=4,j=0$ and $7\le p\le9$, write $P_0\in\{4,5,6\}$ for the representative of $p$. Use the ordinary length domain $1\le x\le P_0$, $x\equiv p\pmod3$; if $x=P_0$, require the actual output state of the seed to lie in the universal predecessor set $U_b$ of Lemma~\ref{lem:universal-four-predecessors}. When $x<P_0$, the ordinary four-track state suffices.

We explain the additional marked domains in the $d=2$ audit. In a nonlast group all near lengths at most six are among the fixed short targets. Thus in $O,J$ both the outward and $A$-side codes must lie among those fixed lengths and their minimum must be at most three; otherwise the $A$-side code must occur among the fixed targets. In a last-connector group of $O,J$, any near length at most three occurs among the completed fixed positions: all the active near targets in the corresponding retirement regimes are at least five, seven in the all-active regime. It suffices to keep marks with either code $0$ or $1$ in a fixed position at most three; this may include more marks than needed. In the remaining five forms keep every mark in a last-connector group. These rules cover~\eqref{eq:serial-short-first-residual} without assuming any upper bound on $L$ or the far lengths.

The independent checker \texttt{verify\_serial\_long147.py} derives all $1036$ groups, with $3650$ marked configurations, from these ordinary length and origin domains. The certificate \texttt{serial\_long147.jsonl.gz} has $280443$ rows and covers $95485390$ required residue-tail cases. In each row the odd offsets begin with the specified old terminal or terminals, or the new root. They follow the initial stem, the fixed outward arm, the connector of length $d$, the ordered variable prefixes, and the odd plain-path vertices. The even offsets follow the corresponding triangles and the even plain-path vertices. The checker reconstructs all actual stem and connector edges, checks the offset permutations, the ordinary terminal state and the prime-supported gcd masks. For each variable arm, the two first-triangle origin edges are separately tested against the outward vertex, $A$, and $B$; intersect precisely the masks selected by the code word. In the new-root case the four signed seed-tail types are absorbed with the optional unit-tail extension edge and the required even shifts, as in Lemma~\ref{lem:triple-adjacent-seeds}. Every required union is the full start class.

The supplementary checker \texttt{verify\_serial\_nine147.py} derives the $42$ groups for the shorter long-connector restrictions $n=4,j=m=1$ or $n=4,j=0$. There are $252$ marks, $13921$ rows and $6306300$ required residue-tail cases, with zero omissions. For $j=m=1$ only the restricted connector profiles contribute. For $j=0,x=P_0$, the mask of the actual terminal state is additionally intersected with membership in $U_b$. The checker derives these sets from the certified predecessor relation and the selectable families, rather than trusting state labels in the data; there are $541$ memberships in the 35 boundary classes.

For completion in the last-connector regime, the ordinary ordered retirement advances the final connector to length $p$ at the odd maximum. Attach the stem-two fork giving the last two triangles and the two arms at $C$. Otherwise retire the shorter targets and advance the connector as in the nonlast proof of Theorem~\ref{thm:long-exterior-graft}. Every surviving side prefix is at most $p$, hence the other active increments are positive and nondecreasing. With two surviving terminals or three canonical terminals use the ordinary two-to-three or ordered three-to-four opening. If three remain, a positive common multiple-of-three growth ensures canonical output, by the subtracted-three condition for $n=4,j=1$ with a long retired side, the restricted bound when needed for $j=m=1$, or $p-x\ge3$ when $n=3,j=0$. If all four remain and $p-x\ge6$, route the four tracks as in Theorem~\ref{thm:unrestricted-routed-five-opening}. In the only other four-active case $p-x=3$ and the current state belongs to $U_b$. After one common block the three continuing side increments are positive, ordered, and fixed by the profile. The selectable opening chooses a state at boundary $b+24$ that realizes those increments and the two far lengths. Lemma~\ref{lem:universal-four-predecessors} provides the block from the present state to that chosen state, then the opening consumes precisely the last two connector triangles. The selected near origins, already labeled, remain unchanged. This proves all asserted cases without a bound on any final length.
\end{proof}

\begin{lemma}[Serial ordinary prefixes for the shorter second connectors]\label{lem:serial-short-exterior}
For $3\le e\le8$, suppose that either there is no variable outward continuation or at least one of the three near targets in $O,J$ is at most six. In the specified local domains the serial exterior graft has the conclusions of Lemma~\ref{lem:serial-long-exterior}.
\end{lemma}
\begin{proof}
Fix $1\le p\le6$. Take the ordinary short-prefix domains of Lemma~\ref{lem:short-exterior-prefix-masks} with $k=4$, with $n=3$ or $4$. These profiles depend on the fixed initial list of near targets at most six, interpreting all remaining targets as at least seven. If $p\ge5$ and all near targets are at most $p$, the preceding last-connector lemma applies instead. Otherwise complete a positive number of the fixed initial near sides when there are any, or none when there are no fixed sides. Place the connector next with length exactly $p$, followed by nonincreasing positive side prefixes at most six, strictly below the corresponding targets. The remaining terminals are in the ordinary one- or two-port state or the canonical three-port state. There can be no four active terminals in these groups. In $d=2$ the two short marks in $O,J$ must occur in the fixed short positions with minimum at most three; in the other forms the $A$-side code must occur there.

The checker \texttt{verify\_serial\_short147.py} independently derives all $2682$ ordinary groups with $7522$ marks from these inequalities and the additional mark condition. It reconstructs the same actual stem, serial connector, and three candidate origins as above, now placing the final connector in the position after the completed sides. The offset permutations, all triangle and plain-tail edges, the exact prefix lengths, and the actual canonical terminal-state masks are verified. The certificate \texttt{serial\_short147.jsonl.gz} contains $396161$ rows and checks $201150950$ required residue-tail cases. The mask unions in the distinct tail classes are full. In particular the verification does not infer coverage from a finite search of actual final lengths.

At the next boundary the connector has exactly two triangles left to $C$, and each surviving near increment is positive and ordered. From one, two or three terminals, respectively, use the stem-two fork, the two-to-three opening, or the canonical ordered three-to-four opening. All these operations are local to the active terminal labels. They add precisely the required triangles and preserve all earlier labels, including the plain tail. The supported differences and the tail shifts give the assertions.
\end{proof}

\begin{lemma}[All-active serial prefixes with three long near targets]\label{lem:serial-selectable-exterior}
Suppose $d=1$, $3\le e\le8$, and the three variable near targets in $O,J$ are all at least seven. In either form the serial graft has the conclusions of Lemma~\ref{lem:serial-long-exterior}.
\end{lemma}
\begin{proof}
The cases $p=1,2$ in $O$ admit a common profile $(p,v_1,v_2,v_3)$ with $6\ge v_1\ge v_2\ge v_3\ge1$ and any prescribed selectable four-port state at its determined next boundary. For $3\le p\le6$ in $O$, instead use a prefix $(p-3,v_1,v_2,v_3)$ with $3\ge v_1\ge v_2\ge v_3\ge1$, whose actual output lies in $U_b$. A zero prefix denotes $B$ itself. After three common triangles on every path, all near prefixes are at most six, so every actual near increment is positive; the final connector has length exactly $p$. The universal predecessor property permits any required selectable output state. For $J$ use the exact common-profile option at $p$ with the side-prefix bound six, or, when $p\ge3$, the same shorter-profile universal-predecessor option. For each fixed profile of the first option, take the intersection of the unions of valid masks over every selectable input state at the actual boundary. Only after this intersection take the union over profiles. In both options the tail regimes are treated separately, with the optional extension edge checked on a unit-tail layout before shifting the start. The universal-predecessor mask is taken at the actual initial state, not at an arbitrary state of the same boundary.

The checker \texttt{verify\_serial\_active147.py} reconstructs the $12$ groups and $72$ marked configurations. The selectable certificate contains $304567$ rows in eight groups and the universal-predecessor certificate contains $2557$ rows in eight groups. It checks all exact permutations, actual origin edges, supported-difference masks, and length and state restrictions. The two kinds of masks are unioned only after the common-profile intersections and the separate tail shifts. The resulting unions cover all $1801800$ required residue-tail cases with no omissions.

For every successful ordinary common-profile or universal-predecessor mask, choose the appropriate selectable opening at the determined boundary with the actual ordered positive near increments and the two far lengths. The same profile realizes that state, directly or after the common block, and the opening adds precisely the remaining two connector triangles and the stipulated arm lengths. This gives each claimed full graft, with the separate old-interval and new-root tail conditions and the same support bound.
\end{proof}

\begin{theorem}[Reduction of outer exterior roots to the shortest connector pairs]\label{thm:serial-outer-exterior-classification}
Let $w$ belong to an exterior arm at the outer branch $A$, at inward distance $D\ge1$ and outward distance $Q\ge0$; denote the other $A$-arm by its length $S$ and the middle exterior length by $L$. If $(d,e)\notin\{(1,2),(2,1),(2,2)\}$, then for all positive arm lengths and every $t\ge1$,
\[
 H(T,w;t)\text{ is uniformly prime}\quad\Longleftrightarrow\quad t\text{ is odd}.
\]
In the positive cases $4\le\tau(H(T,w;t))\le30030$. The analogous statement at $C$ follows by exchanging $A,C$.
\end{theorem}
\begin{proof}
Theorem~\ref{thm:triple-adjacent-all-roots} treats $(d,e)=(1,1)$, and Theorem~\ref{thm:triple-outer-exterior-transfer} treats $d\ge3$. In the other cases $d\in\{1,2\},e\ge3$; use the exterior-root preparation of Theorem~\ref{thm:mixed-exterior-long} to obtain one of the seven local forms at $A$. When $d=2$, the local cases outside~\eqref{eq:serial-short-first-residual} already follow from Lemma~\ref{lem:triple-exterior-transfer} and Theorem~\ref{thm:triple-outer-exterior-transfer}. For $e\ge9$ apply Lemma~\ref{lem:serial-long-exterior}; for $3\le e\le8$ use Lemma~\ref{lem:serial-short-exterior} unless all three variable near lengths are at least seven. That last local domain occurs only for $d=1$ and is handled by Lemma~\ref{lem:serial-selectable-exterior}. These possibilities exhaust the domain of the theorem. All grafts preserve the initial interval, use the exact new vertices, and retain the prime-support and odd-tail conditions. The triangular-block independence obstruction, signed reflection and lower template bound give the conclusions.
\end{proof}

The adjacent topology $(d,e)=(1,1)$ is already classified by Theorem~\ref{thm:triple-adjacent-all-roots}. For outer exterior roots, the remaining connector pairs are therefore $(1,2),(2,1),(2,2)$, with the already covered length-two cases omitted; no additional outer-exterior connector pairs remain. In particular the second connector is no longer unbounded in any remaining outer-exterior proof problem.

\subsection{Completion of the three shortest outer exterior-root connector pairs}

We finish the outer exterior-root classification by treating $(d,e)=(1,2),(2,1),(2,2)$ in the notation of Theorem~\ref{thm:serial-outer-exterior-classification}. For $d=2$ it is sufficient to keep the local residual domain~\eqref{eq:serial-short-first-residual}; for $d=1$ every local near length is allowed. The use of partial zero-prefix masks followed by exact direct cores avoids bounding the actual exterior-arm lengths.

\begin{lemma}[Partial single-triangle continuations at canonical terminal states]\label{lem:outer-unit-partial-continuation}
Let an already labeled interval have next even boundary $b$ and a prescribed tuple of $h$ distinct old odd terminals with offsets
\[
 \sigma\in\{(-1),\ (-3,-1),\ (-9,-3,-1),\ (-5,-3,-1)\},
 \qquad h=|\sigma|.
\]
From the first old terminal attach one triangle, and from its new original vertex attach two arbitrary positive-length triangular arms. From each other old terminal attach a positive-length continuation, with these continuing lengths nondecreasing along the corresponding old ports. There is a certified periodic mask $U^{\rm unit}_{\sigma}$ of even boundaries modulo $30030$ on which the entire extension exists for every such length vector. The respective mask cardinalities are
\[
14924,\qquad 4807,\qquad 3707,\qquad 4561.
\]
All old labels are preserved and every new edge difference is supported on primes at most thirteen. These are sufficient partial masks, not claims about their complements.
\end{lemma}
\begin{proof}
There are $k=h+1\in\{2,3,4\}$ variable exterior paths. Order their positive lengths and mark the $k-2$ old continuing paths in their existing order; the remaining two paths will originate from the new original vertex of the single triangle. Use the ordinary retirement length profiles of Lemma~\ref{lem:short-exterior-direct}: exact lengths when all are at most four, one active path if only the last exceeds four, and the two-track length domain with the last two prefixes $u,v$ satisfying $1\le v\le\min(u,2)$ and $u\le5$. For three or four active tracks use its residue representatives and the ordinary retirement inequalities, with the last prefix at least three shorter than the third-last. These regimes apply also when $k=2$: in the two-active-path regime both actual targets are at least five, so the last residual is at least three and the first is nonnegative. The old continuing marks have increasing position among the sorted lengths. Among equal fixed completed targets place the marked paths first, carrying the origins and preserving the relative order of the old continuations. Since those target lengths are equal, this does not restrict the actual graph.

The checker \texttt{verify\_serial\_unit148.py} independently generates the $15$, $87$ and $394$ marked length groups for $k=2,3,4$, respectively. The certificate \texttt{serial\_unit\_open148.jsonl.gz} consists of $61415$ layouts extracted from the previous certified local single-triangle constructions of Theorem~\ref{thm:triple-unit-short-near}. For each row with specified profile $\ell$, the odd offsets consist of the actual $h$ old terminals, the vertex reached by the connector triangle, and the subsequent original vertices in path order. The even offsets are the corresponding third vertices. The new offsets are precisely the consecutive interval of size $2(1+\sum_i\ell_i)$. The checker reconstructs every edge at its actual incidence, with the old terminal edges at the prescribed tuple $\sigma$, and tests the final ordered output state. A layout at a different old tuple can contribute only after rechecking the changed origin edges with the specified offset. It computes the union of all valid masks for each marked length group and each allowed tuple $\sigma$. Define $U^{\rm unit}_{\sigma}$ to be the intersection of those group masks, for the given number of old terminals. The independent mask computation gives the stated cardinalities. Thus membership in $U^{\rm unit}_{\sigma}$ is sufficient simultaneously for all possible actual ordered residual-length vectors, irrespective of their size.

For every actual vector, apply the selected seed from its group, then the ordered retirement. As in Lemma~\ref{lem:short-exterior-direct}, the leading increments are nonnegative ordered multiples of three, and after the last permitted equal growth/retirement the two remaining increments are nonnegative, ordered, and the last is at least three. In the exact or one-active case there is no retirement to perform or the odd maximum is continued consecutively. The ordinary output-state relation and the supported differences are tested on every layout. All lengths are therefore completed with exactly the next consecutive labels.
\end{proof}

\begin{lemma}[Zero-prefix masks at the middle branch in the shortest outer-stem cases]\label{lem:outer-shortest-zero-masks}
Use the seven exterior-root forms of Theorem~\ref{thm:serial-outer-exterior-classification}, with the entire first connector of length $d$ included and the final-connector prefix of length zero. The terminal representing that zero prefix is the actual vertex $B$. For the three remaining connector pairs, there are certified partial masks depending only on the fixed short near lengths and the marked origins, independently of the arbitrary far lengths. On each mask the full graft exists, with every earlier label preserved and the supported-difference bound. In the four-active-path domain $d=1,e=2$, with all three variable near targets at least seven, the masks cover the entire required start class.
\end{lemma}
\begin{proof}
Take the ordinary marked short-prefix profiles of Lemma~\ref{lem:serial-short-exterior}, now with connector prefix zero. Complete a positive number of initial fixed targets at most six when there are any, and none otherwise. Each surviving side prefix is positive, at most six, nonincreasing in its order and strictly shorter than its target. The connector terminal is $B$ itself, and is distinct from all continuing side endpoints. The marked origin codes $0,1,2$ and the residual domain for $d=2$ are the same as before. The ordinary terminal state is the odd maximum, the two-port state, or the canonical three-port state, according to the number of continuing sides. The checker \texttt{verify\_serial\_zero148.py} independently generates $563$ groups, including $1558$ marks, and reconstructs the states, actual label permutations and edge masks of the $34879$ rows in \texttt{serial\_zero148.jsonl.gz}. The count is $41751710$ required residue-tail cases with $1188$ omitted requirements; these omissions are retained as omissions. The input classes are one modulo three in $O$, zero modulo three in $K$, and every even start in the other forms, with the usual separate seed-tail masks.

For $e=2$, on an admitted ordinary mask append the two reserved triangles to $C$ and both far arms, completing the positive, ordered surviving near increments by the appropriate one-, two- or three-port opening. For $e=1$ (only $d=2$ in the remaining domain), the same preparation has actual terminal tuple $\sigma$ in Lemma~\ref{lem:outer-unit-partial-continuation}. Intersect the root-prefix mask with the pullback of $U^{\rm unit}_{\sigma}$ by its actual interval length, so that the local continuation is permitted at the actual next boundary. The predecessor mask is not replaced with the mask for a two-triangle connector. The optional extension edge is tested before the corresponding tail shift in each case. The certificate and the single-triangle intersection therefore provide partial masks for $e=1$ independently of the arbitrary remaining near and far lengths.

Finally, for $O,J$ in $d=1,e=2$ with all three near targets at least seven, the common-profile selectable method can take profile $(0,v_1,v_2,v_3)$ with $6\ge v_1\ge v_2\ge v_3\ge1$. All side increments are strictly positive and nondecreasing. For each fixed profile and boundary residue intersect the unions of valid masks over every selectable four-port state, then union over profiles, separately for each permitted seed-tail regime. The checker \texttt{verify\_serial\_zero\_active148.py} reconstructs both groups and all twelve origin marks from the $23760$ rows of \texttt{serial\_zero\_active148.jsonl.gz}. There are $300300$ required residue-tail cases, all covered, with the same-profile intersection and optional extension-edge conditions verified. Choose the selectable state required by the actual four-to-five opening, which adds the two remaining connector triangles and all five residual path lengths. No equal growth of the zero-length connector is taken. This proves the all-active assertion.

All preparations and continuations preserve the specified old terminals and the earlier plain tail. The supported differences and separate tail absorption give the masks at every start in the claimed classes.
\end{proof}

\begin{lemma}[Direct retirement cores for the remaining three connector pairs]\label{lem:outer-shortest-direct-complete}
In the three remaining pairs $(1,2),(2,1),(2,2)$, the complete serial exterior graft exists in the seven local forms at $A$ for the required local domains, with arbitrary positive exterior lengths and arbitrary odd positive plain tails in new-root configurations. All previous labels are preserved and all introduced edge differences have prime support at most thirteen.
\end{lemma}
\begin{proof}
Use the six direct retirement regimes of Lemma~\ref{lem:short-exterior-direct}, now on five variable paths in $O,J$ and on four in the remaining forms. The entire initial stem, fixed outward arm if present, and both connectors of their actual lengths are included in each direct seed. Mark the variable-arm origins by codes $0,1,2,3$ at the outward old terminal or root, $A,B,C$, with multiplicities $(1,1,1,2)$ in $O,J$ and $(0,1,1,2)$ otherwise. Within equal fixed completed target lengths order the origin codes, carrying the actual graph incidences. The finite length group fixes the exact completed small lengths, the number of active tracks, and the residues of the leading active targets when appropriate. Retain precisely the allowed ordinary profiles of that group, including the widened five-track entry only when its first active prefix is at least three below the first residue representative.

For every marked direct group, cap the actual ordered lengths at seven, meaning that the capped value seven represents the full unbounded class of lengths at least seven. Enumerate the compatible ordered capped vectors as in the proof of Lemma~\ref{lem:short-exterior-direct}. Fixed positions retain their exact lengths; the active positions have lower bound five or seven according to their retirement regime, and in the three-active regime an active value below seven has the specified residue. These restrictions are necessary for every corresponding actual vector, so allowing any additional compatible capped vectors gives a conservative sufficient mask. In $d=2$, retain only the compatible vectors in~\eqref{eq:serial-short-first-residual}: the condition on code $1$, or codes $0,1$ in $O,J$, depends only on whether the lengths are at most six and at most three and is therefore unchanged by capping. Discard a mark only if none of its compatible capped vectors meets this local residual condition.

From each compatible capped vector extract the non-far targets with codes $0,1,2$. Retain their order from the actual sorted list, and canonicalize only the equal \emph{exact} short targets, since those have the same length. In particular, two positions both capped at seven are not presumed to have equal actual lengths. Thus the extraction gives a marked zero-prefix group of Lemma~\ref{lem:outer-shortest-zero-masks} whose mask is valid for every original length vector with that capped representative. For $e=1$ use its one-triangle masks, and for $e=2$ its two-triangle masks. Intersect over all compatible capped vectors for that direct group and mark, separately for each required tail regime. The resulting mask is sufficient for every underlying actual length vector in the group. Its complement within the required start class is the exact finite requirement for the direct fallback. No omitted preliminary start is thereby asserted to have a labeling.

The verifier \texttt{verify\_serial\_direct148.py} derives all potential direct groups and marks and the complementary requirements from the actual certified preliminary layouts. There are $721$, $970$ and $721$ potential groups for $(2,1),(1,2),(2,2)$, respectively. After intersection of the preliminary masks there remain, respectively, $718$, $366$ and $334$ direct groups, with $7768$, $894$ and $876$ marks of nonempty complement. The number of complementary residue-tail requirements is, respectively,
\[
 16254410,\qquad 13359,\qquad 4506.
\]
The file \texttt{serial\_direct148.jsonl.gz} supplies $227889$ rows for these $1418$ groups, of which $225724$, $1203$ and $962$ rows belong to $(2,1),(1,2),(2,2)$, respectively. The independent checker reconstructs the actual stem, fixed outward path, both distinct connectors, all variable-arm origin edges, and the selected plain tail from each offset list. Every original old label is checked and the new labels form a permutation of the prescribed consecutive interval. At a marked arm its initial two edges are intersected with the mask for the actual marked origin; no coprimality claim is transferred from an earlier placement without checking those edges. It checks the output retirement state, including the actual condition for the enlarged five-port entry, and the supported edge-difference masks. With these exact masks the unions of the direct and guaranteed preliminary masks cover every required start in every marked group and tail regime.

For the chosen direct seed, the length-retirement proof of Lemma~\ref{lem:short-exterior-direct} completes all actual exterior lengths. The exact short lengths do not change, and in the singleton regime continue the odd maximum. In a two-port regime the residuals are nonnegative, ordered, and the last is at least three. With three or more active tracks the leading increments are ordered nonnegative multiples of three, and the final residual exceeds the third-last by at least three. After the ordered retirements the last two-track exit then applies; for an enlarged five-port input the first common growth block fits because of the additional inequality on the first prefix. All of these inequalities depend only on the ordered length profile, not on its marked origin codes. Consequently the actual connector lengths remain exactly $d,e$ and all new labels are consecutive. The checked tail absorption gives every odd positive plain-tail length. This proves the lemma for arbitrary exterior lengths, not only for bounded seed lengths.
\end{proof}

\begin{theorem}[Complete outer exterior-root classification in the three-branch topology]\label{thm:triple-outer-exterior-complete}
Let $T$ have exactly three degree-three vertices $A,B,C$ in their order along the branch path and no vertex of higher degree. Let $w$ be any original vertex on an exterior arm at $A$ or $C$, including its leaf. Then, for every positive connector and exterior-arm length and every positive plain-tail length $t$,
\[
\boxed{\ H(T,w;t)\text{ is uniformly prime}\quad\Longleftrightarrow\quad t\text{ is odd}\ }.
\]
In the affirmative cases $4\le\tau(H(T,w;t))\le30030$.
\end{theorem}
\begin{proof}
By reflecting the branch path if necessary, take the root on an exterior arm at $A$. Theorem~\ref{thm:serial-outer-exterior-classification} treats every connector pair except $(1,2),(2,1),(2,2)$. In those pairs apply the root-position reduction in the proof of Theorem~\ref{thm:mixed-exterior-long}, with exactly the actual inward and outward distances. It gives one of $O,J,G,L,K,Z_1,Z_2$ at $A$, with the remaining variable outward length when present. For $d=2$ the local cases outside~\eqref{eq:serial-short-first-residual} already follow from Theorem~\ref{thm:triple-outer-exterior-transfer} and its local transfer lemma. The remaining cases and all $d=1$ cases follow from Lemma~\ref{lem:outer-shortest-direct-complete}. The original graph is therefore labeled with precisely the specified vertex set and consecutive interval. The triangular-block independence obstruction excludes even $t$; signed reflection and the supported-difference bound give uniform primality and the stated period bound for odd $t$. The earlier lower template bound applies to this branching topology.
\end{proof}

\begin{corollary}[Reduction of the third five-leaf topology to its middle exterior arm]\label{cor:triple-middle-exterior-only}
For a tree with exactly three degree-three vertices and all other degrees at most two, the odd-tail classification with the bounds $4\le\tau\le510510$ is complete at every original vertex except possibly those on the unique exterior arm of the middle branch. In particular, if $s=\min(d,e)\ge2$ and $r=\max(d,e)\ge12$, it is complete at \emph{every} original vertex, as it is in the other unbounded connector regimes of Theorem~\ref{thm:triple-middle-exterior-transfer}. In all these complete cases uniform primality is equivalent to
\[
 t\text{ odd}\quad\Longleftrightarrow\quad
 \alpha(H(T,w;t))\ge\left\lceil\frac{|V(H(T,w;t))|}{2}\right\rceil .
\]
\end{corollary}
\begin{proof}
The two branching-root classifications, Corollary~\ref{cor:triple-connector-interior-complete}, and Theorem~\ref{thm:triple-outer-exterior-complete} cover all branch vertices, all strict connector-interior vertices and all outer exterior vertices, respectively. The only remaining original vertices lie on the unique middle exterior arm. For this arm use the sufficient regimes of Theorem~\ref{thm:triple-middle-exterior-transfer} and the already complete adjacent case. The odd-tail independent-half construction and the even-tail obstruction give the independent-number equivalence.
\end{proof}

The remaining domain at this point of the proof is the middle exterior arm with a shorter connector of length one, or with $2\le s\le8$ and $s\le r\le11$, after removing the established sufficient regimes. The next subsection completes this domain in Theorem~\ref{thm:triple-middle-exterior-complete}.

\subsection{The middle exterior arm: serial preparations and bounded independent forks}

Let $w$ be an original vertex on the unique exterior arm of the middle branch $B$, with inward distance $D\ge1$ to $B$ and remaining outward distance $Q\ge0$. Write $s=\min(d,e)$ and $r=\max(d,e)$ for the two connector lengths. By the root-position reduction in the proof of Theorem~\ref{thm:mixed-exterior-long}, it suffices to work in the seven local forms $O,J,G,L,K,Z_1,Z_2$, with the stem now reaching $B$. If an outward continuation is present in $O,J$, write $H$ for its actual remaining positive length. Otherwise there is no variable outward path.

We use a serial preparation in which the whole shorter connector is included first, reaching one of the outer branches, and the final two triangles of the other connector are reserved. The paths at the reached outer branch are the two near exterior arms. The second connector, unlike the outer-root serial preparation, must start at the \emph{middle branch} reached by the initial stem, not the outer branch reached by the first connector. With a variable outward continuation, there are three nonconnector near targets: the two exterior lengths at the reached outer branch and $H$. Without it there are two.

\begin{lemma}[Middle exterior roots with a unit shorter connector and $r\ge3$]\label{lem:middle-exterior-unit-long}
For $s=1,r\ge3$, the seven local forms admit the full middle-exterior graft for every positive near and far length, with no restriction on the total size. All old labels are preserved, the new labels constitute the stipulated consecutive interval, and all introduced edge differences have prime support at most thirteen. The new-root forms permit arbitrary odd positive plain tails.
\end{lemma}
\begin{proof}
Put $p=r-2$. Use $n=4$ in $O,J$ and $n=3$ otherwise. In the serial geometry the origin code $0$ denotes the outward terminal or new root, code $1$ the first reached vertex $B$, and code $2$ the outer branch reached by the unit connector. In every ordered prefix the connector has code $1$, both outer near arms have code $2$, and code $0$ occurs exactly when the variable outward arm is present. Among equal fixed short targets their origins may be ordered with code $0$ first. This symmetry keeps the exact actual graph.

For $p\ge7$ use the ordinary long-prefix domains of Lemma~\ref{lem:serial-long-exterior}, the narrower $n=4,j=m=1$ connector-prefix bound for $p=7,8,9$, and, in the all-active case with these three values of $p$, the universal predecessor state restriction when $x=P_0$. The same last-connector regimes apply for $p=5,6$ and all near targets at most $p$. The length domains are identical but the marked origin masks must be checked in the middle exterior geometry.

The independent checker \texttt{verify\_middle\_serial149.py} derives $697$ ordinary groups with $1537$ marks, $179412$ rows and $39874835$ requirements in \texttt{middle\_long149.jsonl.gz}. The narrower data \texttt{middle\_nine149.jsonl.gz} give $42$ groups, $126$ marks, $11092$ rows and $3153150$ requirements. The whole initial stem, the fixed outward path when present, and the first connector of length one have the actual incidence in the offset lists. For every variable path the two first-triangle edges are checked at each of the three possible origins, and the masks for code $1$ on the connector, code $2$ on the two near exterior arms, and code $0$ on the outward arm are intersected. All old labels, new permutations, internal edges, permitted profiles and the actual terminal state are verified. In particular the shorter long-connector cases that require a universal predecessor state use the verified membership in $U_b$ at the actual boundary, not an arbitrary ordinary entry. The full required masks are covered in all long groups and the narrower supplemental groups.

After the long-prefix preparation, the length-retirement arithmetic in Lemma~\ref{lem:serial-long-exterior} uses only the ordered active terminal states. It does not require the already assigned paths to share an origin. In the last-connector case it reaches length $p$ at the odd maximum and uses the stem-two fork at the far branch. If the connector is nonlast, after retiring the shorter sides the surviving side increments are positive and ordered. With two or three active ports use the two-to-three or canonical three-to-four opening. If all four remain, common growth of at least six permits the four-to-five route, and growth of exactly three uses the universal predecessor state and selectable opening. In all cases the reserved two triangles of the second connector reach the remaining outer vertex, as required.

For $1\le p\le6$ outside the last-connector cases, use the ordinary short-prefix profiles with the whole unit connector. Complete a positive number of fixed near targets when there are any, otherwise none. The second-connector prefix is exactly $p$, its origin is $B$, and each surviving near prefix is nonincreasing in its order, positive and strictly below its target. The ordinary output states are the odd maximum, the two-port state and the canonical three-port state. The certificate \texttt{middle\_short149.jsonl.gz} has $1780$ groups, $3212$ marks, $202197$ rows and $85185100$ residue-tail requirements, including the zero-prefix groups. The independent masks have no omission for $p=1,\ldots,6$. The same file contains partial masks for $p=0$; no complete coverage is inferred for that value. With one, two or three active ports the respective local opening adds exactly the remaining two connector triangles and all residual sides, without changing earlier labels.

For $O,J$ with all three near targets at least seven use common-profile selectable masks at $(p,v_1,v_2,v_3)$, $6\ge v_1\ge v_2\ge v_3\ge1$, or, if $p\ge3$, universal-predecessor masks at $(p-3,v_1,v_2,v_3)$ with $3\ge v_1\ge v_2\ge v_3\ge1$. In the latter case a zero prefix denotes $B$ itself, not the other branching vertex. After a common block of three triangles all side prefixes are at most six; the actual side increments are therefore still positive and ordered. The common-profile masks intersect over every selectable state at a fixed profile and its determined boundary before unioning over profiles. The universal-predecessor masks depend on the actual old tuple at the seed boundary. For the new-root forms use the separate tail variants and test the extension edge before the relevant tail shift. The checker \texttt{verify\_middle\_active149.py} rechecks the $14$ selectable groups with $276832$ rows and the eight universal-predecessor groups with $2412$ rows, using the files \texttt{middle\_select149.jsonl.gz} and \texttt{middle\_universal149.jsonl.gz}. There are $1051050$ requirements in the final union. Their union is full for $p=1,\ldots,6$, with partial masks retained for $p=0$. Select the required state after the determined prefix and optional equal block and apply the four-to-five opening at the two reserved triangles.

These constructions exhaust all relevant near target profiles. Every new label is used, and all edge origins, including that of the second connector, are preserved in the completion.
\end{proof}

\begin{lemma}[Bounded middle-exterior preparations with independently reserved forks]\label{lem:middle-exterior-bounded-prep}
In the bounded connector domain $2\le s\le8$, $s\le r\le11$ outside the previous sufficient regimes of Theorem~\ref{thm:triple-middle-exterior-transfer}, there are certified partial start masks for the full middle-exterior graft, with all exterior lengths at the outer branches arbitrary. They depend on the local form, on $s,r$, and on the outward target capped at $r+7$ in $O,J$. In the five other forms there is no outward target. Every required start is covered for $r\ge8$. The other masks will be supplemented below.
\end{lemma}
\begin{proof}
Choose either connector as the one on which two final triangles are reserved. Write its full length as $f$ and the other full length as $g$, so $\{f,g\}=\{s,r\}$, and use initial connector prefix lengths
\[
 p=f-2,\qquad 0\le v<g,\qquad p+v>0 .
\]
The last condition makes the two actual connector terminals distinct when one prefix is zero. Both prefixes leave $B$. The remaining distance to the other outer branch is $c=g-v>0$. For $O,J$ cap $H$ at $C=r+7$, using $H_0=\min(H,C)$; the capped upper value represents every actual $H\ge C$.

In the forms without a variable outward arm, or when that arm is completed in advance (possible in this prefix option only if $H_0<C$), require the connector terminals to be $b-3,b-1$, with the reserved-two-triangle connector first. Here $b$ is the actual next even boundary, congruent to one modulo three. Configuration $F$ of Theorem~\ref{thm:reserved-connector-completion} adds both exterior forks, for every positive remaining $c$.

If the outward arm is not completed, take its prefix $h$ with $0\le h\le6$ and $h<H_0$; a zero outward prefix denotes its actual root or old origin, not another new vertex. The two connectors and the outward endpoint must be distinct. The first terminal is the reserved-two-triangle connector, and the other two are ordered by the actual residual increments $c,H-h$. For a capped upper target, $H-h\ge r+1>c$, so that order holds for every actual $H\ge C$. Otherwise the exact lengths decide the order, with either order allowed at equality. Require the actual canonical three-port state $b+q(b),b-3,b-1$. If $c\ge6$, Theorem~\ref{thm:independent-forks-reserved} completes the independent forks and the outward continuation. For $c=3,4,5$, restrict the start to the universal partial ordered masks reconstructed by \texttt{verify\_q\_short\_partial.py}, as in Lemma~\ref{lem:middle-bounded-prep}; use the mask for the actual order of $c,H-h$, pulled back by the actual consumed interval length. The proof here makes no use of a full independent-fork theorem for $c\le5$, and the active three-port option for $c=1,2$ is not used.

For $r\le6$, use these options for every local form and all possible capped outward targets. For $r\ge7$ in the stated bounded connector domain, only $O,J$ with $H\ge7$ need to be checked by Theorem~\ref{thm:triple-middle-exterior-transfer}. The checker \texttt{verify\_middle\_bounded149.py} derives the $1039$ groups of these exact/capped length options and verifies the $115444$ rows of \texttt{middle\_bounded149.jsonl.gz}. Each layout contains the initial stem, fixed outward path when present, and the three specified paths (two without variable outward), with their real origins at $B$ or the outward origin. It tests their offset permutations, distinct terminal identities, the required terminal state and supported-difference masks, and intersects the active-option mask with the appropriate actual continuation mask before absorbing the tail alternatives. Both connector orientations are tested at their specified lengths. There are $26451425$ required cases, with $855451$ omitted requirements. Every omitted case has $r\le7$; this is also checked directly. No restriction on the outer-arm lengths is used in these masks. This proves the assertion.
\end{proof}

\begin{lemma}[Supplementary serial preparations in the bounded middle-exterior domain]\label{lem:middle-exterior-serial-supp}
For the bounded connector pairs with $r\le7$ of the preceding lemma, the serial geometry of Lemma~\ref{lem:middle-exterior-unit-long}, now with the entire shorter connector of length $s$, provides additional partial masks. They depend on the fixed near targets at most six and their actual outward mark, and are otherwise valid for arbitrary near targets at least seven and arbitrary far lengths.
\end{lemma}
\begin{proof}
Write $p=r-2$ and use the ordinary short serial prefix groups, with the indicated whole connector of length $s$ and the $p$ prefix of the other connector starting at $B$. For each marked group, obtain a guaranteed previous mask by intersecting the bounded-preparation masks over every compatible capped value of $H$. If the marked outward target is fixed at most six, use that exact value. Otherwise intersect over $7,8,\ldots,r+7$, including the upper capped class. In the nonvariable forms take the group with no outward target. If a target or pair is already covered by Theorem~\ref{thm:triple-middle-exterior-transfer}, that previous mask is full. A missing mask is not treated as full merely because a different outward target could be labeled.

For ordinary groups, take the complement of this previous mask and search the same profiles as before, with a positive number of initial fixed near sides completed when any are present, and all unfinished near prefixes positive, nonincreasing and strictly below their targets. For a zero connector prefix the terminal is $B$, distinct from the continuing side endpoints. The independently derived ordinary supplementary domains contain $1443$ nonempty-complement groups with $2029$ marks. The checker \texttt{verify\_middle\_supp149.py} reconstructs the actual two connector origins, the first connector of length $s$, the local stem and fixed outward path, every new-label permutation, supported edge differences, and the ordinary output state. The file \texttt{middle\_supp149.jsonl.gz} contains $76373$ rows for $21887585$ complementary requirements. After its union with the guaranteed earlier masks there remain $59$ omitted residue-tail requirements in these ordinary groups. Each valid seed is completed by its one-, two- or three-port opening, since the last two connector triangles are still required.

In the all-active domain, the outward target and both near exterior targets are at least seven. Use the same-profile selectable preparation of Lemma~\ref{lem:middle-exterior-unit-long} at $(p,v_1,v_2,v_3)$, $6\ge v_1\ge v_2\ge v_3\ge1$, or for $p\ge3$ the universal predecessor alternative at $(p-3,v_1,v_2,v_3)$ with side prefixes at most three. The actual stem includes the whole shorter connector, and the remaining connector origin is $B$. The verifier \texttt{verify\_middle\_active\_supp149.py} checks the $25$ nonempty-complement groups. ACTIVEThe file \texttt{middle\_supp149.jsonl.gz} contains $76373$ rows for $21887585$ complementary requirements. After its union with the guaranteed earlier masks there remain $59$ omitted residue-tail requirements in these ordinary groups. The selectable mask is intersected over every desired state at its fixed profile and boundary before unioning, and the universal predecessor alternative checks actual membership before the common block. Both options preserve positive ordered residual side increments and the separate new-root tail variants. Choose the selectable output needed for the actual lengths and apply the four-to-five opening. The resulting masks are valid independently of the actual remaining near and far lengths. The unproved complements of these and the ordinary supplementary masks are the direct-core requirements of the following lemma.
\end{proof}

\begin{lemma}[Direct middle exterior cores on the final complementary masks]\label{lem:middle-exterior-direct-complete}
The remaining middle exterior cases of the three-degree-three topology admit the full exterior graft in every local form, with all prescribed lengths, the earlier labels unchanged, and every introduced edge difference supported on primes at most thirteen.
\end{lemma}
\begin{proof}
For $(s,r)=(1,2)$ use the partial ordinary and all-active masks at $p=0$ from Lemma~\ref{lem:middle-exterior-unit-long}. For $2\le s\le r\le7$ outside the established sufficient domains, use the union of the bounded preparation masks of Lemma~\ref{lem:middle-exterior-bounded-prep} and the supplementary serial masks of Lemma~\ref{lem:middle-exterior-serial-supp}. The adjacent $(1,1)$ case is already known; $r\ge8$ with $s\ge2$ is covered by the bounded lemma or the earlier sufficient regimes.

Sort the four variable exterior lengths (five in $O,J$), use the direct retirement length groups of Lemma~\ref{lem:short-exterior-direct}, and mark the outward arm when present by code $0$, the two arms on the shorter-connector outer branch by code $2$, and the two on the other outer branch by code $3$. The two connectors both begin at $B$, rather than forming a serial chain from the stem end to the final branch. Canonicalize codes only among equal fixed completed lengths. When $s=r$, the two outer branches may be exchanged, carrying their actual exterior-arm origins with them. Retain the lexicographically smaller of the two code words after canonically ordering equal fixed targets. For $s<r$ no exchange is used.

In the pair $(1,2)$ cap all sorted targets at seven. In the bounded pairs cap at $C=r+7$ so that the exact or capped outward target for the earlier bounded preparations is determined. The capped value represents the full unbounded upper class. Enumerate every compatible capped vector of each direct group: the fixed lengths must be exact, the active lengths satisfy the regime's lower bound, and those leading active lengths with specified residue representatives must have that residue whenever their capped value is below $C$. All actual ordered length vectors give one of these compatible vectors. For $r=7$ and $s\ge2$ the nonvariable and $H\le6$ domains are already complete, so keep only compatible outward targets $H\ge7$ in the remaining domain. No upper bound is placed on an actual exterior length.

From each compatible vector extract the actual capped outward value (when present) and the near group consisting of the outward arm and the two shorter-connector exterior arms, with the appropriate mark. Only equal \emph{exact} short targets at most six are ordered by code; positions represented by the cap, or by the unbounded near category at least seven, retain their original sorted order. For each such vector take the union of its bounded mask and its appropriate serial prefix mask (or just the serial zero-prefix mask for $(1,2)$). When $s=r$, take the union of the masks for the two possible choices of the near outer fork for this same vector, before intersecting. Then intersect over all compatible vectors separately for each tail regime. This is a guaranteed mask for every actual length assignment in the marked direct group. Any extra compatible vectors in this finite enumeration can only reduce that sufficient mask. Its complement is the direct fallback requirement.

The checker \texttt{verify\_middle\_direct149.py} derives these requirements from the actual preliminary layout certificates and verifies the file \texttt{middle\_direct149.jsonl.gz}. The final complement contains $946$ groups, $4184$ marks and $3315990$ residue-tail requirements. For every record reconstruct the stem, its fixed outward arm if present, the two actual connectors of lengths $s,r$ from the same vertex $B$, all variable-arm paths, and any plain tail, checking the old labels and exact permutations of the full new interval. The actual marked origin edges, all other triangle and plain-tail edges, the allowed length profile and terminal-state masks are tested, including the restriction on enlarged five-port states. The two actual outer vertices remain distinct, and both forks are attached at their true endpoints. The unions with the independently derived previous masks cover every required residue-tail case.

The final retirement has the same ordered residual inequalities as in Lemma~\ref{lem:short-exterior-direct}, including the gap of at least three for the final residual after the earlier common exits. Thus the known one- through five-port extensions give precisely the eventual lengths, and the broader five-port entry is used only when at least one common block fits. The plain-tail absorption and supported differences are preserved. This completes the proof over unbounded actual exterior-arm lengths.
\end{proof}

\begin{theorem}[Complete middle exterior-root classification in the three-branch topology]\label{thm:triple-middle-exterior-complete}
Let $T$ have exactly three degree-three vertices $A,B,C$ in their order along the branch path and no vertex of higher degree. Let $w$ be any original vertex on the unique exterior arm at $B$, including its leaf. For every positive connector length, every positive exterior-arm length, and every positive tail length $t$,
\[
 H(T,w;t)\text{ is uniformly prime}\quad\Longleftrightarrow\quad t\text{ is odd}.
\]
In the positive cases $4\le\tau(H(T,w;t))\le30030$.
\end{theorem}
\begin{proof}
Necessity follows from the triangular-block independence obstruction. For odd $t$, take an even full-interval start by signed reflection. Use the root-position reduction of Theorem~\ref{thm:mixed-exterior-long}, now with the first stem reaching $B$. The adjacent topology is Theorem~\ref{thm:triple-adjacent-all-roots}. For $s=1,r\ge3$, use Lemma~\ref{lem:middle-exterior-unit-long}. The previous long regimes of Theorem~\ref{thm:triple-middle-exterior-transfer} cover the indicated unbounded connector domains. For all remaining bounded pairs use Lemma~\ref{lem:middle-exterior-bounded-prep}, the supplementary masks of Lemma~\ref{lem:middle-exterior-serial-supp}, and their direct complements together with $(1,2)$ in Lemma~\ref{lem:middle-exterior-direct-complete}. These possibilities exhaust all root forms and lengths. The even-tail independence obstruction proves necessity. Signed reflection, the supported-difference period and the lower template bound give the assertions for all starts.
\end{proof}

\subsection{Synthesis: all five-leaf triangular expansions}\label{subsec:five-leaf-synthesis}

\begin{theorem}[Uniform prime classification of all five-leaf triangular expansions]\label{thm:five-leaf-triangular-all-roots}
Let $T$ be any tree with exactly five leaves, $w$ any original vertex, and $t\ge1$. For its triangular expansion with the added plain terminal path,
\[
\boxed{\begin{aligned}
 H(T,w;t)\text{ is uniformly prime}
 &\quad\Longleftrightarrow\quad t\text{ is odd}\\
 &\quad\Longleftrightarrow\quad
 \alpha(H(T,w;t))\ge\left\lceil\frac{|V(H(T,w;t))|}{2}\right\rceil .
\end{aligned}} .
\]
All original root positions, connector lengths, exterior-arm lengths and the positive plain-tail length are unrestricted. In every affirmative case,
\[
4\le\tau(H(T,w;t))\le510510.
\]
\end{theorem}
\begin{proof}
The tree degree identity gives
\[
\sum_{v:\deg_T(v)\ge3}(\deg_T(v)-2)=5-2=3.
\]
The only degree-excess partitions of three are $3$, $2+1$, and $1+1+1$. Thus the branching topologies are a single degree-five vertex, a degree-four and a degree-three vertex, or three degree-three vertices. The first is completely classified by Theorem~\ref{thm:five-spider-triangular-all-roots}; the second by Theorem~\ref{thm:mixed-degree-all-roots-complete}. In the third topology, the three branching vertices lie in order along a unique path: the minimal subtree containing them has either two ends with the third on their path, or a fourth branching point if none is internal, and the latter contradicts the specified degree excess. The branching-root theorems, Corollary~\ref{cor:triple-connector-interior-complete}, Theorem~\ref{thm:triple-outer-exterior-complete}, and Theorem~\ref{thm:triple-middle-exterior-complete} exhaust all original root positions in that topology. Each of these classifications supplies the stated bounds and odd-tail equivalence.

Finally, the triangular-block bound excludes an independent half for an even positive tail, whereas for an odd tail one may take every triangle's third vertex and alternating vertices of the added path to obtain an independent half. This proves the independent-number equivalence and completes the unified classification.
\end{proof}

\section{Finite-state composition along decorated spines}\label{nav:sec:decorated-spines}

The preceding five-leaf classification does not extend without qualification to all trees: the triangular bouquets in Theorem~\ref{thm:bouquet-obstruction} are expansions of stars, and the unit-tail examples fail once the number of spokes reaches eight. Rather than bound the total number of branching vertices, we now bound the size of the local rooted trees off a spine. This leads to an extension principle whose finite verification is independent of the number of spine vertices and the global order.

Let $\mathcal D$ be a finite alphabet of rooted trees, including the one-vertex tree denoted by $0$. A word $u=c_1\cdots c_h$ over $\mathcal D$ specifies a spine of $h$ new vertices. At its $i$th vertex graft the rooted tree $c_i$ by identifying its root with that spine vertex. If $e(c)$ is the number of edges of $c$, put
\[
 m(u)=\sum_{i=1}^h(1+e(c_i)).
\]
There are two types of tiles. A continuation tile attaches the first new spine vertex by a triangular edge to an existing odd maximum $b-1$, where $b$ is the first unused even label. All new tree edges are expanded into triangles. It uses the $2m(u)$ new labels $b,b+1,\ldots,b+2m(u)-1$, with the last spine vertex carrying their maximum. An initial tile instead has a plain leaf at the first spine vertex, without the old maximum or its two incident triangle edges. The leaf carries the first even label $b$. It uses the same interval of order $2m(u)$, since the first new triangle has been replaced by an initial spine vertex and its plain leaf. In both cases all original tree vertices have odd labels.

Fix an even squarefree modulus $P$ and let $\mathcal R_P=\{0,2,\ldots,P-2\}$. For each type and word $u$, let $M(u)\subseteq\mathcal R_P$ be the union of valid start residues of a finite collection of tile layouts, all of whose edge differences are supported on the primes dividing $P$. The two types have separate collections. Define a required prefix mask by
\[
 R(c)=\mathcal R_P\quad(c\in\mathcal D),\qquad
 R(uc)=R(u)\setminus M(u)\quad(c\in\mathcal D).
\]
Only prefixes with nonempty required masks need layouts. In this recurrence the word order is fixed; none of its side trees is permuted with a different spine position.

\begin{lemma}[A bounded-prefix criterion for infinite tile languages]\label{lem:spine-prefix-composition}
Suppose that for some positive integer $L$ the continuation tile collection satisfies
\[
 \begin{cases}
 R(u)\subseteq M(u),&1\le |u|\le L,\ u\text{ ends in }0,\\
 R(u)\subseteq M(u),&|u|=L.
 \end{cases}
 \tag{*}
\]
Then every finite word ending in $0$ can be appended at any specified odd maximum using successive continuation tiles, each involving at most $L$ spine steps. The last spine vertex is again at the largest label. Conversely, for a tile library with maximum tile length $L$, if every word ending in $0$ can be tiled at every even boundary, then $(*)$ holds for that library.

If a separate initial tile library satisfies $(*)$ with maximum length $L_0$, then the same words, interpreted as a whole rooted spine including its root, can be labeled on an even-start interval with a unit plain leaf at its first spine vertex, that leaf receiving the minimum. Only the first tile is of the initial type. All the other tiles are continuation tiles.
\end{lemma}
\begin{proof}
Fix a current even boundary $b$ and a nonempty word ending in $0$. Read the first successive prefixes, keeping $b$ fixed. If one of length at most $L$ has a layout valid at $b\bmod P$, use it. If none is valid, the start remains in the recursively defined required mask of every inspected prefix. If the word ends before length $L$, its terminal symbol is $0$ and the first condition contradicts this; otherwise the second condition at length $L$ contradicts it. Thus a nonempty prefix can always be consumed. Its new odd maximum is the old port of the next tile, and the next boundary remains even. The unconsumed suffix, if nonempty, still ends in $0$. Induction on the word length completes the construction. Every edge internal to a tile is verified, and the single common original vertex carrying the old port is preserved; no additional edges join the interiors of different tiles.

For the converse, a residue in $R(u)\setminus M(u)$ has no valid first tile of length at most $|u|$. If $u$ ends in $0$, this contradicts the assumed existence of the tiling of $u$. If $|u|=L$, append a $0$ to $u$ if needed; the assumed tiling again has no possible first tile since its length is at most $L$. The initial library is used just once by the same first-prefix argument. Subsequent nonempty suffixes are handled by the continuation construction. This proves the assertion over all word lengths, without verifying a finite upper bound on those lengths.
\end{proof}

\begin{lemma}[Certified prefix tiles for all rooted decorations of at most four edges]\label{lem:spine-four-edge-tiles}
Let $\mathcal D_4$ consist of every rooted tree with at most four edges. Both tile collections of Lemma~\ref{lem:spine-prefix-composition} satisfy the bounded-prefix criterion with $P=30030$ and continuation lookahead $L=5$ and initial lookahead $L_0=5$. All introduced edge differences have prime support at most thirteen.
\end{lemma}
\begin{proof}
The local rooted trees can be specified by their successive parent indices, with the spine vertex indexed by zero and each newly added side vertex indexed in order starting at one. All seventeen types are listed here:
\[
\begin{array}{c|l@{\qquad}c|l@{\qquad}c|l}
0&()&1&(0)&2&(0,0)\\
3&(0,1)&4&(0,0,0)&5&(0,0,2)\\
6&(0,1,2)&7&(0,1,1)&8&(0,0,0,0)\\
9&(0,0,0,3)&a&(0,1,0,3)&b&(0,0,2,3)\\
c&(0,0,2,2)&d&(0,1,1,1)&e&(0,1,1,3)\\
f&(0,1,2,3)&g&(0,1,2,2)&&
\end{array}
\]
Their completeness can be tested without an external enumeration: enumerate a rooted tree on $n$ vertices by the multiset of its rooted child trees with total order $n-1$, and canonically sort the recursive child codes. For $1\le n\le5$ this gives respectively $1,1,2,4,9$ types, with their codes exactly those in the displayed table.

For each word index the old formal spine vertex first, then the new spine vertices interspersed with their rooted side trees, in the specified parent-index order. The edge order is the spine step into each new vertex followed by its side edges in that order. Each record gives the start representative, the list of odd offsets (with the formal old offset $-1$ first), and the list of even offsets in edge order. In a continuation record, every listed edge has a third vertex with the indicated even offset. In an initial record discard the formal old vertex and its incident edges: the first even offset is zero and is the plain leaf of the first new spine vertex. No arithmetic restriction involving the discarded old label is imposed in an initial record. The verifier tests the permutation of new odd and even offsets, the prescribed last spine maximum, the minimum initial leaf and every actual edge. For each actual edge it tests the prime support and computes the start mask by
\[
 \gcd(b+x,b+y)=\gcd(b+x,|x-y|).
\]
Since all differences are supported on the primes dividing $P$, this is an exact residue condition for \emph{every} integer start. It then derives the required prefix masks from scratch using the recurrence and tests both conditions of $(*)$. No complete word or global order is bounded in that test.

The files \texttt{spine\_tiles150.jsonl.gz} and \texttt{spine\_root150.jsonl.gz} contain the continuation and initial layouts, respectively. The independent checker \texttt{verify\_spine\_tiles150.py} reconstructs all rooted shape codes and the actual triangle and plain-leaf incidences, including the different first incidences of the two tile types, and replays the masks. For the continuation library the successive prefix levels contain $17,272,2975,1819,102$ groups; altogether $5185$ groups with $49685$ retained layouts and $2575177$ required word-residue pairs are checked. For the initial library the corresponding numbers are $17,272,2244,2482,272$ groups; altogether $5287$ groups with $45387$ layouts and $2781149$ required word-residue pairs. In particular both libraries have no remaining required prefixes at their maximum lookahead; there is no uncovered required mask at a prefix ending in $0$. This proves the lemma.
\end{proof}

\begin{theorem}[Uniform prime classification of triangular expansions with arbitrarily long decorated spines]\label{thm:spine-four-edge-all}
Let $T$ be a nontrivial tree and $w$ an original vertex of $T$. Suppose there is a path $P_T$ in $T$ starting at $w$ such that for each vertex $v$ of the path the rooted tree consisting of $v$ and all off-path components attached there has at most four edges. Neither the length of $P_T$ nor the number of branching vertices of $T$ is bounded. Then, for every positive terminal length $t$,
\[
 H(T,w;t)\text{ is uniformly prime}
 \quad\Longleftrightarrow\quad t\text{ is odd}
 \quad\Longleftrightarrow\quad
 \alpha(H(T,w;t))\ge\left\lceil\frac{|V(H(T,w;t))|}{2}\right\rceil.
\]
In every positive case $\tau(H(T,w;t))\le30030$; if $T$ has a branching vertex or $\deg_T(w)\ge2$, then also $\tau(H(T,w;t))\ge4$.
\end{theorem}
\begin{proof}
The independence obstruction is the triangular-block bound of Corollary~\ref{cor:linear-triangulated-trees}. For sufficiency take odd $t$. Enlarge the path at the end other than $w$ until it reaches a leaf, if needed. This can only remove edges from its off-path decoration, and every newly encountered off-path rooted component is contained in that original decoration. Thus the four-edge condition is preserved, and the final spine symbol is $0$. Each vertex of the path, including $w$, has one decoration from $\mathcal D_4$. The ordered list of these decorations is a word ending in $0$.

First take an even start $a$ for the full interval. Since $t$ is odd, its final $2|V(T)|$ labels start at the even integer $b=a+t-1$. Apply Lemmas~\ref{lem:spine-prefix-composition} and~\ref{lem:spine-four-edge-tiles} to the entire decoration word, using the initial library for the first tile. The result is a labeling of $H(T,w;1)$ on precisely this final subinterval, with its plain leaf at $b$. Lengthen the plain leaf through the preceding $t-1$ labels in decreasing order. Consecutive labels are coprime, so all edges of the actual longer tail are valid and every label is used exactly once. This works for signed intervals by the same difference criterion. The graph has even order for odd $t$, and signed reflection converts an odd-start interval into an even-start interval, proving all starts. For each fixed residue class of the full interval modulo $30030$, the sequence of tile choices can be fixed, because the boundary updates add only the consumed even lengths. Reflection similarly supplies the odd-residue templates. Hence $\tau\le30030$, with the lower bound given by Proposition~\ref{prop:triangular-branch-template-lower}.
\end{proof}

\begin{corollary}[Unbounded branching, including off-spine branching]\label{cor:spine-four-edge-infinite-families}
For arbitrary spine length and any positive odd tail, the triangular expansion of every caterpillar with at most four pendant tree leaves at each spine vertex is uniformly prime when the terminal path is attached at a spine endpoint. The same conclusion holds with the pendant leaves replaced, independently at each spine vertex, by any rooted decoration with at most four edges, including decorations with branching vertices away from the spine. In particular the classification holds for families with arbitrarily many base-tree vertices of degree six and arbitrarily many branches outside the spine, despite the absence of any bound on the number of triangular blocks or any lower bound on the terminal length other than one.
\end{corollary}
\begin{proof}
The chosen spine is the path of Theorem~\ref{thm:spine-four-edge-all}. Four pendant leaves at each interior spine vertex yield vertices of degree six in arbitrarily long spines. The decoration with parent list $(0,1,1,1)$ contains a degree-four vertex off the spine; repeating it at arbitrarily many positions gives the asserted off-spine branching. The theorem applies also at terminal length one.
\end{proof}

The local size hypothesis differs from a bound on the total number of leaves, as the spine itself can grow without limit. It also differs from an arbitrary maximum-degree bound: a small degree alone does not impose a uniform bound on the sizes of rooted off-spine components. The theorem therefore provides an infinite compositional class not covered by the five-leaf theorem, without asserting the unrestricted independence characterization that the triangle bouquets disprove.

\subsection{Two-frontier composition and unrestricted roots of decorated spines}

For the one-frontier composition of Theorem~\ref{thm:spine-four-edge-all}, the terminal path must be attached at the beginning of a suitable spine. An arbitrary interior attachment requires growth in both spine directions. Two fixed consecutive odd terminal labels do not in general allow even the final two bare triangular steps. We use a residue-dependent pair of terminals and let either direction retire once its decoration word is exhausted.

\begin{lemma}[A residue-dependent two-frontier state]\label{lem:spine-two-frontier-state}
Put $P=30030$ and let $b$ be the first unused even label. Except for $b\equiv-2,-4\pmod P$, there is a canonical odd offset $q(b)\in\{3,5,7,9,11\}$ such that the two old odd vertices at $b-q(b),b-1$ admit any of the four pairs of bare triangular arm increments
\[
 (1,1),\quad(1,2),\quad(2,1),\quad(2,2)
\]
on exactly the next $2(i+j)$ labels for each increment pair $(i,j)$. All added edge differences are supported on the primes at most thirteen. The canonical choice is the least offset in the given set satisfying these four conditions with this prime support, with all new original vertices odd and triangle third vertices even. Among the even start classes modulo $P$, the canonical offsets have the following multiplicities:
\[
\begin{array}{c|rrrrr}
q&3&5&7&9&11\\\hline
\text{classes}&8866&5720&273&142&12.
\end{array}
\]
\end{lemma}
\begin{proof}
For each pair $(i,j)$, order the two old odd offsets as $-q,-1$, the new odd offsets along the first and then the second track, and the even offsets along the corresponding edges. There are $((i+j)!)^2$ permutation pairs, at most $576$. Reconstruct the three edges of each actual triangle. Discard any layout having an unsupported difference; for the rest take the gcd masks of all edges and their union over layouts. Intersect the four masks for each $q$ and remove the classes assigned to smaller $q$. The independent program \texttt{verify\_two\_spine151.py} enumerates these permutations and computes the exact masks using the difference identity. It gives the displayed multiplicities and verifies that their union is the set of all even classes except $-2,-4$. The calculation concerns full start classes by the prime support condition; it does not assert impossibility at the two omitted boundaries for arbitrary larger extensions. The stated state is required only at actual continuing two-frontier boundaries.
\end{proof}

For two nonempty words $U,V$ over the alphabet $\mathcal D$ of Lemma~\ref{lem:spine-prefix-composition}, each ending in $0$, a continuation tile reads a nonempty prefix $u$ of $U$ and $v$ of $V$. Use the two old terminals in their numerical order, with label offsets $-q(b),-1$. New vertices follow the two decorated spine prefixes from their respective old terminals, consuming $2(m(u)+m(v))$ labels. Write $a_1,a_2\in\{0,1\}$ for whether the respective word has a nonempty suffix after its prefix, and $j=a_1+2a_2$. If $j=3$, the two new terminals must have the canonical pair of labels at the new even boundary, in either numerical order. If $j=1$ or $2$, the terminal of the continuing word must have the largest new odd label, and the terminal of the exhausted word is unrestricted. For $j=0$, neither terminal has a further requirement.

An initial tile starts at an original spine-center vertex, includes one whole rooted decoration there, with an arbitrary marked vertex of that decoration as the root of the plain terminal path, then reads nonempty prefixes of both outward decorated words. It includes a plain path of length $t_0=1$ or $3$ at the marked vertex. It has no old terminals. All original vertices and the middle vertex of a length-three plain path have odd labels. For $t_0=3$ its plain leaf has the smallest label, whereas for $t_0=1$ the plain leaf is unrestricted among the even labels. If the decoration symbol is $c$, the initial tile uses precisely $2(1+e(c)+m(u)+m(v))+t_0-1$ labels. Its output requirements are given by the same four values of $j$.

\begin{lemma}[A finite prefix test for two continuing words]\label{lem:two-spine-prefix-test}
Suppose finite layout libraries are given for the preceding two types of tiles with prime support in $P$. For each ordered pair of first symbols, and every compatible pair of suffix indicators, require all even start classes with the canonical state in the continuation case and all even start classes in the initial case. In the initial case also include every needed marked decoration and $t_0$. A prefix with last symbol different from $0$ must have indicator one; a prefix with last symbol $0$ permits either indicator. Let $R(u,v,j)$ denote the required mask (with the initial decoration and path length fixed), and $M(u,v,j)$ the mask of its layouts. When $R\setminus M$ is nonempty, require that $j\ne0$. Read the next symbol on a continuing track, choosing the one with smaller consumed triangle count when both continue, and the first at equality. For each possible next symbol and its compatible indicator, pass the entire uncovered mask to that extended prefix, retaining the other indicator. Union masks if an extended prefix is reached more than once.

If this test terminates with no unresolved masks by a fixed bound on $|u|+|v|$, then the libraries label arbitrary pairs of words ending in $0$, beginning either from the canonical old state or with the initial tile, and with no bound on the whole word lengths. When only one direction remains, the ordinary one-frontier library of Lemma~\ref{lem:spine-prefix-composition} suffices, provided it covers the same alphabet.
\end{lemma}
\begin{proof}
For any prescribed words and current even start, read the two first symbols and their actual indicators. A valid layout of their tile finishes the current prefix selection. Otherwise the actual pair of words gives one of the specified children and the same start residue is in its required mask. A further symbol exists on the selected continuing track by its indicator. If both words have ended, the required mask must already be covered. Since all remaining masks vanish within the lookahead bound, some tile is obtained. It consumes at least one symbol from each word. If both suffixes remain, the verified output state is canonical at the new boundary, and the two numerical terminal positions determine the order of the next pair of words. Both suffixes still end in $0$. If exactly one suffix remains, its verified terminal is the maximum and the one-frontier lemma applies. If neither remains the construction is complete. Induction on the sum of the remaining word lengths proves the claim. An initial tile uses the same prefix-reading argument, after which only continuation tiles are needed. Each attachment uses its actual old terminal without altering any previously assigned label. This guarantees a bijection on the entire interval and checks every edge of the expanded tree and its plain tail.
\end{proof}

\begin{lemma}[Certified two-frontier libraries for three-edge decorations]\label{lem:two-spine-three-edge-libraries}
For the eight rooted decoration types $0,1,\ldots,7$ in Lemma~\ref{lem:spine-four-edge-tiles}, the continuation and both initial libraries of Lemma~\ref{lem:two-spine-prefix-test} satisfy its prefix criterion. Every marked vertex of each initial decoration is allowed. The continuation library requires at most seven read symbols in total, and the initial libraries require at most $7$ read symbols. All introduced edge differences are supported on the primes at most thirteen.
\end{lemma}
\begin{proof}
For an initial tile the two spine directions are interchangeable, since they both leave the same center. Thus the first symbol and indicator pairs may be put in lexicographic order before beginning the test. Also two marked vertices of the same local rooted decoration may be identified precisely when a rooted automorphism exchanges them. Use the recursive rooted tree code obtained by sorting child codes, with an extra bit indicating the marked vertex. Equality of the resulting codes is equivalent to rooted marked-tree isomorphism, by induction on the number of vertices. The independent checker derives the representative indices for the eight local rooted decorations, respectively,
\[
 (0),\ (0,1),\ (0,1),\ (0,1,2),\ (0,1),\ (0,1,2,3),\
 (0,1,2,3),\ (0,1,2).
\]
These represent all marked roots, including off-spine vertices. There is no symmetry identification between the two input terminals of a continuation tile, which are ordered by their actual numerical labels.

The continuation records are in \texttt{two\_spine\_cont151.jsonl.gz}. The initial records are in \texttt{two\_spine\_root1151.jsonl.gz} (unit tail) and \texttt{two\_spine\_root3151.jsonl.gz} (three-edge tail). Each record gives prefix words, indicators and, for initial tiles, the central decoration, mark and path length. The odd offsets follow the old vertices (if any), the initial decoration with its center (if any), and the newly read vertices and side trees of the two tracks. For an initial path of length three its middle odd offset follows all original vertices. The even offsets follow their tree-edge triangles, then the one or two even vertices of the plain path in their actual path order. The checker reconstructs the complete list of actual edges, verifies all offset permutations, the input state, the appropriate output state, and the minimum leaf when required. For a continuing two-frontier output it pulls back the exact mask of the canonical offset at the determined next boundary. Every edge mask is computed using the difference identity and prime support, with no reliance on a discovery program's claimed coverage. Finally it enumerates the initial prefix groups and propagates only the actual uncovered masks by Lemma~\ref{lem:two-spine-prefix-test}.

The continuation library has $12537$ groups, $39518$ checked layouts and $2906865$ prefix-residue requirements, with maximum lookahead $7$. The unit-tail initial library has $44991$ groups, $144838$ checked layouts and $15503922$ prefix-residue requirements, with maximum lookahead $7$. The three-edge-tail initial library has $46125$ groups, $171989$ checked layouts and $16161885$ prefix-residue requirements, with maximum lookahead $7$. In all three libraries the two-completed groups have no omissions, and all remaining required masks are exhausted within the indicated bound. The one-frontier completion for this alphabet is already supplied by Lemma~\ref{lem:spine-four-edge-tiles}. This proves the lemma over all starts and arbitrary whole word lengths.
\end{proof}

\begin{theorem}[All-root uniform prime classification for three-edge decorated spines]\label{thm:spine-three-edge-all-roots}
Let $T$ be a nontrivial tree admitting a path such that at every path vertex its entire rooted off-path decoration has at most three edges. For every original vertex $w$ of $T$, including every off-spine vertex, and every positive terminal length $t$,
\[
 H(T,w;t)\text{ is uniformly prime}\quad\Longleftrightarrow\quad t\text{ is odd}\quad\Longleftrightarrow\quad
 \alpha(H(T,w;t))\ge\left\lceil\frac{|V(H(T,w;t))|}{2}\right\rceil.
\]
The spine length, number of leaves and number of branching vertices are unrestricted. In the affirmative cases $\tau(H(T,w;t))\le30030$, and $\tau\ge4$ if $T$ has a branching vertex or $\deg_T(w)\ge2$.
\end{theorem}
\begin{proof}
Extend the given path at its ends to leaves, if necessary. Every newly traversed vertex lies in a former endpoint decoration; its new off-path decoration is contained in that former rooted tree. The three-edge bound is preserved. If the root $w$ is a path endpoint, use Theorem~\ref{thm:spine-four-edge-all}. Otherwise $w$ belongs to the unique local rooted decoration of an interior spine vertex $z$, possibly $w=z$. The two directions from $z$ give nonempty ordered decoration words, both ending in $0$, and the mark of $w$ is known in the central decoration. Necessity follows from the triangular-block independence bound. Assume $t$ odd and take an even full-interval start $a$, by signed reflection if necessary. For $t=1$ use an initial tile with $t_0=1$ from $a$, then the two-word prefix construction. For $t\ge3$ use an initial tile with $t_0=3$ starting at $a+t-3$, and the same construction on that final subinterval. The outer plain leaf carries $a+t-3$ and can be lengthened by the preceding $t-3$ labels consecutively in decreasing order. In either case Lemmas~\ref{lem:two-spine-three-edge-libraries} and~\ref{lem:two-spine-prefix-test} label both complete spine directions with all their actual side trees. This uses precisely the full interval. The residue-dependent states and mask choices can be fixed for each full start class modulo $30030$, so reflection gives the stated template bound, and Proposition~\ref{prop:triangular-branch-template-lower} supplies the lower bound.
\end{proof}

In particular, the result covers arbitrary-root triangular expansions of all caterpillars having at most three additional leaves at each spine vertex, as well as their bounded-size rooted side-tree generalizations. It places no lower bound on the odd plain terminal length, so it is independent of the dominant-terminal hypotheses of Corollary~\ref{cor:linear-triangulated-trees}. The three-edge all-root class and the four-edge spine-end class are complementary; neither requires case enumeration by the total number of leaves.

\subsection{All-root composition for four-edge decorations}

The two-frontier argument can be extended to the full seventeen-type alphabet of Theorem~\ref{thm:spine-four-edge-all}. To reduce the initial domain, it is useful not to insist on reading one symbol of each outward word at the first tile.

\begin{lemma}[One-direction initial tiles and exact residual masks]\label{lem:spine-one-direction-initial}
In the initial construction of Lemma~\ref{lem:two-spine-prefix-test}, one may first read a nonempty prefix of just one outward word, leaving the center as the old terminal of the untouched word. If the read word continues, require its new terminal and the center to carry the canonical pair of Lemma~\ref{lem:spine-two-frontier-state} at the next boundary, in either order. If the read word finishes, require the center to carry the largest odd label. All side edges of the initial decoration and of the read prefix, and the actual marked plain path of length $t_0$, are included. The minimum-leaf condition is unchanged for $t_0=3$.

For each central decoration with its mark and $t_0$ fixed, let $M_1(s,a)$ be the mask of such tiles reading a single symbol $s$, with $a\in\{0,1\}$ indicating whether that word continues. If $u,v$ are the first symbols of the two outward words and $a_1,a_2$ their indicators, the initial mask required of the ordinary two-direction prefix test may be reduced to
\[
 R(u,v,a_1+2a_2)=\mathcal R_P\setminus
 \bigl(M_1(u,a_1)\cup M_1(v,a_2)\bigr).
\]
\end{lemma}
\begin{proof}
Both outward words are nonempty, and the two directions leave the same original center. A valid one-direction tile gives a labeled central decoration and one actual outward prefix, with all new labels lying in a complete interval. If the read word continues, the two specified endpoints are distinct, since the prefix is nonempty; the center is still the endpoint of the untouched word. Order the two continuing words by the numerical labels of their actual endpoints and apply the two-frontier continuation construction. If the read word ends, the only remaining word leaves the center at the verified odd maximum, so use the one-frontier construction. The same argument applies with the two outward words interchanged. Thus the union of the two masks is sufficient, independently for each start and pair of indicators. Its complement is precisely the additional requirement on the ordinary initial prefix test. No full coverage of either one-direction mask is presumed.
\end{proof}

\begin{lemma}[Full four-edge two-frontier tile libraries]\label{lem:four-edge-two-frontier-libraries}
For the entire alphabet $\mathcal D_4$ of Lemma~\ref{lem:spine-four-edge-tiles}, the canonical two-frontier continuation library and the two marked initial libraries of Lemmas~\ref{lem:two-spine-prefix-test} and~\ref{lem:spine-one-direction-initial} satisfy the finite prefix criterion. All initial marks are allowed. The continuation library uses at most $9$ read symbols in total, and the two initial libraries at most $7$. All introduced edge differences have prime support in $P=30030$.
\end{lemma}
\begin{proof}
Use the unchanged canonical pair of Lemma~\ref{lem:spine-two-frontier-state}; no new boundary state is assumed in this extension. The independent checker \texttt{verify\_two\_spine152.py} derives the seventeen rooted decoration types and their marked automorphism representatives by recursive child codes, as in Lemma~\ref{lem:two-spine-three-edge-libraries}. The numbers of marked representatives, in the alphabet order $0,1,\ldots,9,a,\ldots,g$, are
\[
 1,2,2,3,2,4,4,3,2,4,3,5,4,3,5,5,4,
\]
with total $56$. The same interchange of the two initial directions is permitted, but the two old continuation terminals remain ordered by their actual labels.

First the file \texttt{spine\_initial\_one152.jsonl.gz} gives the one-direction layouts. The checker uses the actual initial shape, omitting the second outward prefix, so its designated second endpoint is the central vertex itself. Its prescribed output state is checked with the same rule as before. There are $2016$ such groups and $127243$ retained layouts, covering $29616186$ of the $30270240$ single-symbol start requirements. The checker derives the two-direction initial residual masks by the union in Lemma~\ref{lem:spine-one-direction-initial}, not by a list of exclusions supplied by the search. For the unit-tail and three-edge-tail initial domains the required first-pair counts are thereby reduced from $143783640$ each to $429999$ and $504526$, respectively.

The continuation file \texttt{two\_spine\_cont152.jsonl.gz} and the initial files for the two tail lengths are verified by streaming the finite prefix test, layer by layer, reconstructing every required mask from scratch. The initial files are \texttt{two\_spine\_root1152.jsonl.gz} (unit tail) and \texttt{two\_spine\_root3152.jsonl.gz} (three-edge tail). In each record every triangle edge and every actual plain-path edge is checked, together with the permutation of the used offsets, the old labels, and the precise canonical output state or retiring-terminal condition. The root mark specifies the actual vertex in the central decoration adjoining the path. The continuation library has $441000$ groups, $1108816$ checked layouts and $17151696$ prefix-residue requirements, with maximum lookahead $9$. The unit-tail residual library has $20325$ groups, $47126$ checked layouts and $779145$ prefix-residue requirements, with maximum lookahead $6$. The three-edge-tail residual library has $20101$ groups, $48386$ checked layouts and $803686$ prefix-residue requirements, with maximum lookahead $7$. At every two-completed prefix the required mask is exhausted; intermediate omissions at a continuing prefix are propagated by the exact rule of Lemma~\ref{lem:two-spine-prefix-test}. The last prefix layers have no unresolved masks. The one-frontier library for this same alphabet was already proved in Lemma~\ref{lem:spine-four-edge-tiles}. This establishes the claimed libraries.
\end{proof}

\begin{theorem}[All-root classification for four-edge decorated spines]\label{thm:spine-four-edge-all-roots}
Let $T$ be a nontrivial tree having a path such that the entire rooted off-path decoration at every vertex of that path has at most four edges. For every original vertex $w$ of $T$ and every positive integer $t$,
\[
 H(T,w;t)\text{ is uniformly prime}\quad\Longleftrightarrow\quad t\text{ is odd}\quad\Longleftrightarrow\quad
 \alpha(H(T,w;t))\ge\left\lceil\frac{|V(H(T,w;t))|}{2}\right\rceil.
\]
There is no bound on the number of spine vertices, leaves or branching vertices. The root may be any spine or off-spine vertex. In the affirmative cases $\tau(H(T,w;t))\le30030$, with $\tau\ge4$ when $T$ has a branching vertex or $\deg_T(w)\ge2$.
\end{theorem}
\begin{proof}
Extend the given spine to leaf endpoints, preserving the four-edge bound, exactly as in Theorem~\ref{thm:spine-three-edge-all-roots}. A root at an endpoint is covered by Theorem~\ref{thm:spine-four-edge-all}. Any other root is a marked vertex in the central decoration of an interior spine vertex, with two nonempty outward words ending in $0$. For odd $t$, take an even full start by signed reflection. Use $t_0=1$ if $t=1$, otherwise $t_0=3$, on the final subinterval beginning at $a+t-t_0$. Apply the initial one-direction masks if available, otherwise the certified two-direction residual library, and complete the two words by Lemmas~\ref{lem:two-spine-prefix-test} and~\ref{lem:four-edge-two-frontier-libraries}. In the three-edge-tail case lengthen the minimum-labeled leaf by assigning the preceding $t-3$ labels consecutively in decreasing order. The residue-dependent choices give the same bound $30030$ on the number of whole-interval templates. Necessity and the lower bound are exactly the triangular-block independence obstruction and Proposition~\ref{prop:triangular-branch-template-lower}.
\end{proof}

In particular this includes arbitrary-root triangular expansions of caterpillars with at most four added leaves at each spine vertex, as well as independent substitutions of arbitrarily varied rooted side trees of up to four edges. The quantitative threshold on decoration size is local; the theorem permits arbitrarily many vertices of base-tree degree six and arbitrarily many off-spine branching vertices with a single plain terminal leaf.

\section{Chains of squares joined by paths}\label{nav:sec:square-chains}\label{sec:squarechains}

\begin{definition}[Cycle chains]\label{def:cycle-chain}
A chain of vertex-disjoint cycles joined by paths is obtained by arranging cycles in a linear order and joining consecutive cycles by paths with no internal vertices on the cycles or other joining paths. A square chain uses cycles of length four. The joining paths and the distances between attachment vertices within cycles are separate parameters.
\end{definition}

We next construct connected uniformly prime graphs with an arbitrary number of vertex-disjoint squares. The attachment vertices in each square may be adjacent or opposite, independently of the other squares.

\begin{lemma}[Square with prescribed terminal labels]\label{lem:squareterminals}
Let $uvwxu$ be a square, and attach paths $u-p-P$ and $h-q-Q$, where $h=v$ or $h=w$. For every positive integer $a$, the resulting eight-vertex graph admits an $a$-prime labeling with $f(P)=a$ and $f(Q)=a+7$.
\end{lemma}
\begin{proof}
The entries in Table~\ref{tab:squaretemplates} are offsets from $a$, with the terminal offsets fixed at $0$ and $7$. Each row is a permutation of the eight offsets. The last column lists all unordered offset pairs on edges whose difference exceeds one. All remaining edges join consecutive integers. For an offset pair $(i,j)$, coprimality is equivalent to $\gcd(a+i,j-i)=1$.

\begin{table}[ht]
\centering\small
\begin{tabular}{clrrrrrrl}
\toprule
$h$ & Condition & $u$ & $v$ & $w$ & $x$ & $p$ & $q$ & Nonconsecutive pairs\\
\midrule
$v$ & $a\not\equiv1\pmod3$ &2&5&4&3&1&6& $(2,5)$\\
$v$ & $a\equiv1\pmod3,\ 5\nmid a$ &4&3&2&1&5&6& $(1,4),(0,5),(3,6)$\\
$v$ & $a\equiv1\pmod3,\ 5\mid a$ &4&1&6&5&3&2& $(1,4),(1,6),(0,3),(2,7)$\\
\bottomrule
\end{tabular}
\caption{Endpoint-prescribed templates for adjacent attachments. The opposite-attachment templates are given below.}\label{tab:squaretemplates}
\end{table}
For $h=v$, the three rows cover all starting integers. The listed differences are $3$ or $5$, and the conditions exclude divisibility of the smaller label by the corresponding prime.

For $h=w$, the following table gives a complete set of templates for opposite attachments; its conditions are checked by the same difference criterion.
\begin{center}\small
\begin{tabular}{lrrrrrrl}
\toprule
Condition & $u$ & $v$ & $w$ & $x$ & $p$ & $q$ & Nonconsecutive pairs\\
\midrule
$a\not\equiv1\pmod3$, odd &2&3&4&5&1&6& $(2,5),(4,6)$\\
$a\not\equiv1\pmod3$, even &3&2&5&4&1&6& $(2,5),(1,3)$\\
$a\equiv1\pmod3$, even, $5\nmid a$ &1&2&3&4&5&6& $(1,4),(1,5),(0,5),(3,6)$\\
$a\equiv1\pmod3$, odd, $5\nmid a$ &4&1&2&3&5&6& $(1,4),(0,5),(2,6)$\\
$a\equiv1\pmod3$, odd, $5\mid a$ &4&1&6&5&3&2& $(1,4),(1,6),(0,3),(2,6),(2,7)$\\
$a\equiv1\pmod3$, even, $5\mid a$ &5&4&1&6&3&2& $(1,4),(1,6),(3,5),(0,3),(2,7)$\\
\bottomrule
\end{tabular}
\end{center}
The six conditions exhaust all starting integers. In the last two rows, the differences five occur only at offsets $1$ and $2$, so neither smaller label is divisible by five. Differences two or four have odd smaller labels by the parity condition, and differences three have smaller labels not divisible by three. This verifies all edges and proves the lemma.
\end{proof}

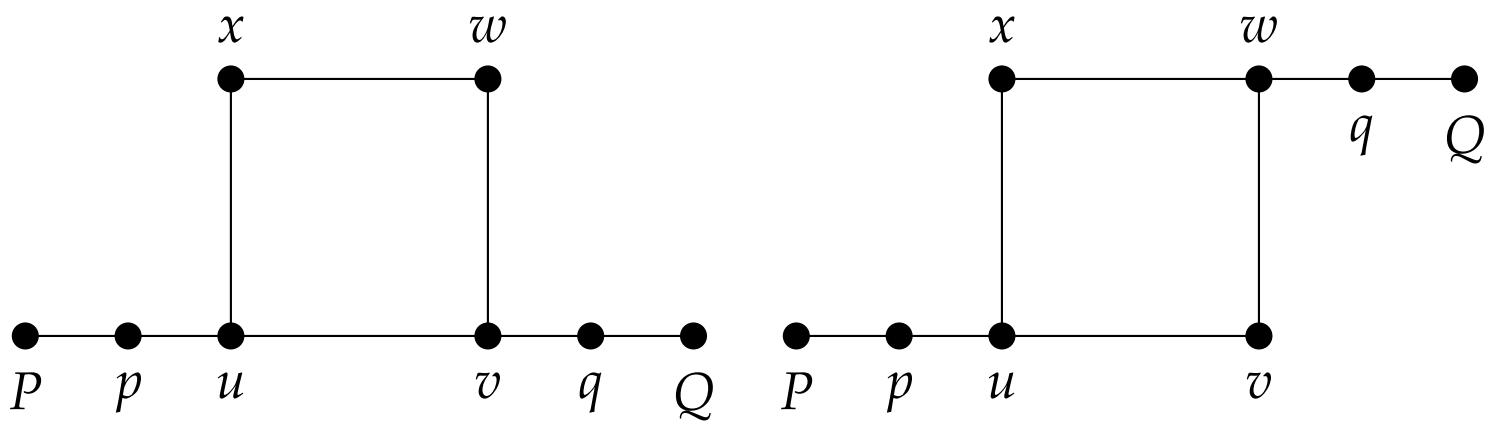
\begin{figure}[ht]
\centering
\begin{tikzpicture}[scale=.85,every node/.style={font=\small},dot/.style={circle,fill=black,inner sep=1.8pt}]
\foreach \k/\h in {0/v,6/w}{
\begin{scope}[xshift=\k cm]
\coordinate (u) at (0,0);\coordinate (v) at (2,0);\coordinate (w) at (2,2);\coordinate (x) at (0,2);
\coordinate (p) at (-.8,0);\coordinate (P) at (-1.6,0);
\ifnum\k=0\coordinate (q) at (2.8,0);\coordinate (Q) at (3.6,0);\else\coordinate (q) at (2.8,2);\coordinate (Q) at (3.6,2);\fi
\draw (u)--(v)--(w)--(x)--cycle (u)--(p)--(P) (\h)--(q)--(Q);
\foreach \z in {u,v,w,x,p,P,q,Q} \node[dot] at (\z) {};
\foreach \z in {u,v,p,P,q,Q} \node[below=3pt] at (\z) {$\z$};
\foreach \z in {w,x} \node[above=3pt] at (\z) {$\z$};
\end{scope}}
\end{tikzpicture}
\caption[Square gadgets with prescribed terminal labels]{The two square gadgets of Lemma~\ref{lem:squareterminals}: adjacent and opposite attachments.}\label{fig:squaregadgets}
\end{figure}

\begin{theorem}\label{thm:squarechains}
Let $m\ge1$ and take $m$ vertex-disjoint squares. In square $i$, choose distinct vertices $u_i,h_i$. Join $h_i$ to $u_{i+1}$ by a path of length $\ell_i\ge5$ for $1\le i<m$, with all internal vertices new and distinct. Attach pendant paths of lengths $r,s\ge2$ to $u_1,h_m$, respectively. Then the resulting graph is uniformly prime, has order
\[
N=4m+r+s+\sum_{i=1}^{m-1}(\ell_i-1),
\]
and has $N+m-1$ edges.
\end{theorem}
\begin{proof}
Reserve the first two edges of each incident connecting or terminal path at each square to form the eight-vertex gadget of Lemma~\ref{lem:squareterminals}. These gadgets are disjoint because every connecting path has length at least five. Between consecutive gadgets there are exactly $\ell_i-5$ additional vertices. The initial and final terminal paths have $r-2$ and $s-2$ additional vertices, respectively.
Partition an arbitrary interval of $N$ consecutive positive integers in the order of the chain, allocating eight consecutive labels to each gadget and one label to each additional vertex. Apply Lemma~\ref{lem:squareterminals} to each gadget, with its incoming and outgoing terminals assigned the smallest and largest labels of its block. Every edge outside the gadgets joins consecutive labels. Thus all edges have coprime labels and every label is used exactly once. Counting vertices and edges gives the asserted formulas.
\end{proof}

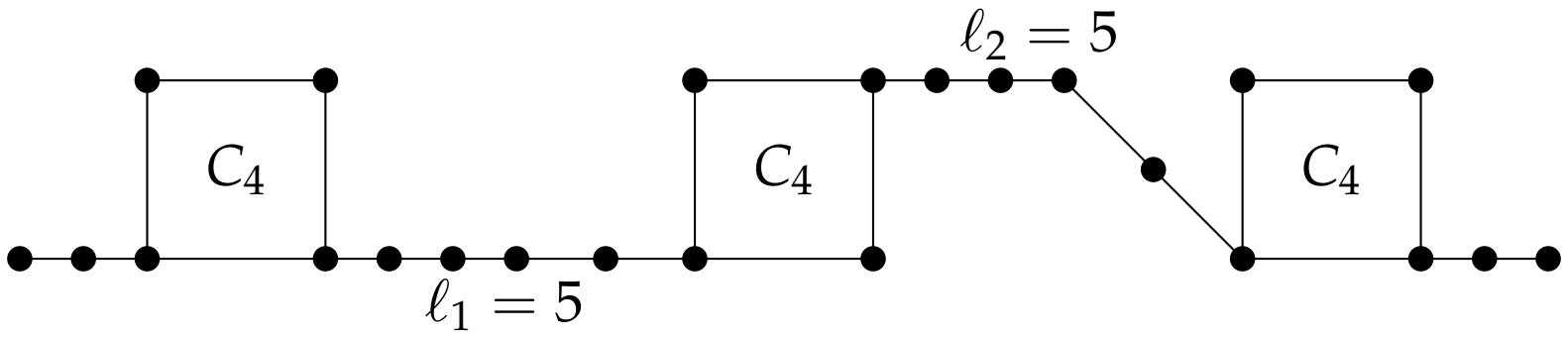
\begin{figure}[ht]
\centering
\begin{tikzpicture}[scale=.85,dot/.style={circle,fill=black,inner sep=1.7pt}]
\foreach \i in {0,1,2}{\begin{scope}[xshift=4.3*\i cm]
\draw (0,0)--(1.4,0)--(1.4,1.4)--(0,1.4)--cycle;
\foreach \x/\y in {0/0,1.4/0,1.4/1.4,0/1.4}\node[dot] at (\x,\y) {};
\node at (.7,.7) {$C_4$};\end{scope}}
\draw (0,0)--(-.5,0)--(-1,0) (1.4,0)--(1.9,0)--(2.4,0)--(2.9,0)--(3.6,0)--(4.3,0)
(5.7,1.4)--(6.2,1.4)--(6.7,1.4)--(7.2,1.4)--(7.9,.7)--(8.6,0)
(10,0)--(10.5,0)--(11,0);
\foreach \x/\y in {-.5/0,-1/0,1.9/0,2.4/0,2.9/0,3.6/0,6.2/1.4,6.7/1.4,7.2/1.4,7.9/.7,10.5/0,11/0}\node[dot] at (\x,\y) {};
\node[below] at (2.8,0) {$\ell_1=5$};\node[above] at (7,1.4) {$\ell_2=5$};
\end{tikzpicture}
\caption[A chain of squares]{A chain of three squares with mixed adjacent and opposite attachments, $r=s=2$ and $\ell_1=\ell_2=5$.}\label{fig:squarechain}
\end{figure}
Theorem~\ref{thm:squarechains} permits independently varying connecting lengths and attachment types. In particular, it gives uniformly prime cactus graphs with arbitrarily many cycles. The restrictions on connecting and terminal path lengths are sufficient conditions; their sharpness is not asserted.

The exact square-chain construction fixes the cycle gadgets and the allowable connector lengths. The quantitative two-terminal theorem in Section~\ref{sec:two-terminal} extends the concatenation principle to arbitrary prescribed connected cores after attaching trees. In particular, bounded-chromatic cores then admit near-linear-order two-terminal extensions. The attached-tree statement does not replace the explicit square gadgets for the original cactus families.

\section{Mixed cycle chains and branching cactus graphs}\label{nav:sec:mixed-cactus}
We give two complementary constructions. The first is symbolic and permits arbitrarily long cycles and shared cut vertices. The second permits arbitrary attachment distances for a substantial finite range of cycle lengths, and concatenation produces infinitely many graphs. A further symbolic construction uses the two labelings of perfect binary trees to obtain branching cactus graphs without adding vertices to the original tree.

\subsection{Dyadic chains with selective pendant leaves}
\begin{theorem}[Chains with arbitrary cycle lengths]\label{thm:dyadic-cactus-chain}
Let $m_1,\ldots,m_k\ge3$. In each of $k$ initially disjoint cycles $C_{m_i}$ choose two adjacent vertices $u_i,v_i$. Join $v_i$ to $u_{i+1}$ by a path of length $\ell_i\ge1$, with new internal vertices, or identify them if $\ell_i=0$. Attach terminal paths of lengths $r,s\ge0$ at $u_1,v_k$, respectively, with $r+s$ odd. Put
\[
 D_i=2^{\lceil\log_2(m_i-1)\rceil},\qquad q_i=D_i+1-m_i.
\]
There is a uniformly prime cactus obtained from this graph by attaching exactly $q_i$ pendant leaves to vertices of cycle $i$ and one additional leaf on each odd-length connecting path. The leaves can be distributed as specified in the construction below. Its order is
\[
 N=1+r+s+\sum_{i=1}^k D_i+
               \sum_{i=1}^{k-1}\bigl(\ell_i+\mathbf1_{\ell_i\text{ odd}}\bigr),
\]
and its edge count is $N+k-1$. In particular $0\le q_i\le m_i-3$; no additional cycle leaves are needed when $m_i=2^j+1$.
\end{theorem}
\begin{proof}
Use a linear sequence of offset positions, beginning with the $r$ edges of the first terminal path. For cycle $i$ reserve a segment from a position $b_i$ to $b_i+D_i$, including its endpoints. Place $u_i$ at $b_i$ and $v_i$ at $b_i+D_i$. The cycle path from $u_i$ to $v_i$ that omits their common edge has $m_i$ vertices. Place these vertices in their path order at all the positions
\[
 b_i,b_i+2,\ldots,b_i+D_i
\]
and any $m_i-(D_i/2+1)$ of the $D_i/2$ intermediate positions of opposite parity. This number is nonnegative, since $D_i$ is the least power of two at least $m_i-1$. The remaining $q_i$ positions are assigned to new leaves, each adjacent to either of the two neighboring positions in the displayed list, independently. Thus successive vertices of the cycle path have offset differences one or two, while the edge $u_iv_i$ has difference $D_i$. All nonunit differences within the cycle join offsets of the same parity as $b_i$.

For a positive even $\ell_i$ place the connecting path at consecutive positions. For an odd $\ell_i$ give it a segment of span $\ell_i+1$ and skip any one interior position whose parity is opposite to that of its endpoints. Give this position to a new pendant leaf attached to either of its numerical neighbors on the path. The resulting path has $\ell_i$ edges, with just one difference-two edge. For $\ell_i=0$, use the same offset for the identified vertex (there is only one vertex). Finish with the $s$ consecutive edges of the last terminal path. Endpoints of consecutive segments are shared only where the construction requires a single vertex. Every position from $0$ to $N-1$ is occupied exactly once, and each $b_i$ has parity $r$, since every cycle span and connecting span is even. Every nonunit edge difference is a power of two and joins two offsets of parity $r$.

Because $N$ is even, for an arbitrary positive start $a$ use the label $a+j$ at position $j$ if $a+r$ is odd, and use $a+N-1-j$ otherwise. In the selected template the endpoints of every nonunit edge receive odd labels, so their common divisor, which divides a power of two, is one. Unit-difference edges are consecutive and are coprime. This proves uniform primality using just two templates.

The order follows from the total span. The construction joins cycles by bridges or identifies single vertices, so it is a connected cactus with exactly $k$ cycles and hence $N+k-1$ edges. If $m_i-1=D_i$ then $q_i=0$; otherwise $D_i/2<m_i-1$, so $q_i\le m_i-3$.
\end{proof}

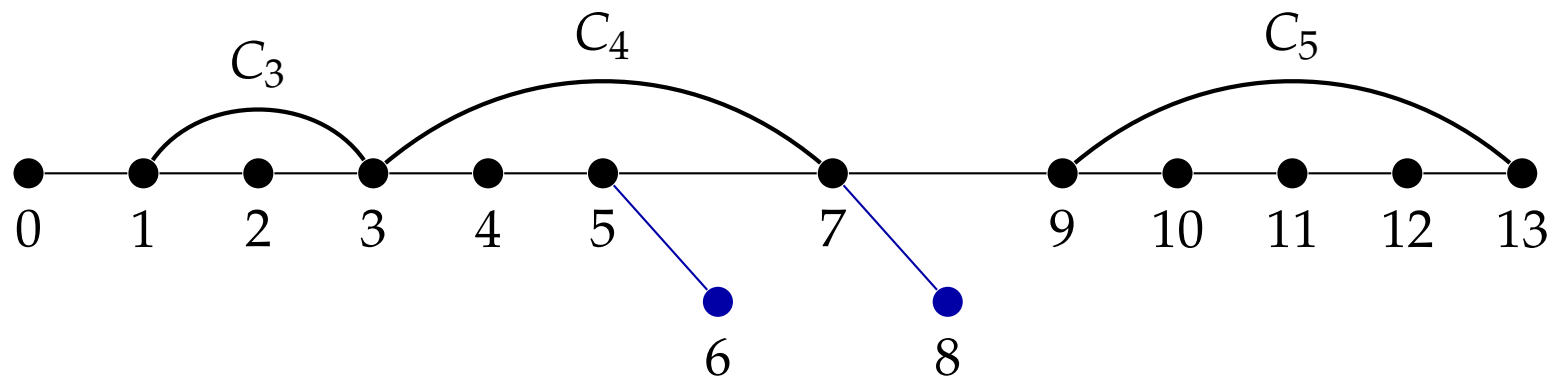
\begin{figure}[htbp]
\centering
\begin{tikzpicture}[x=.76cm,y=.85cm,v/.style={circle,fill=black,inner sep=2pt},extra/.style={circle,fill=blue!65!black,inner sep=2pt},font=\small]
\foreach \i in {0,1,2,3,4,5,7,9,10,11,12,13}
  \node[v,label=below:$\i$] (p\i) at (\i,0) {};
\foreach \i/\j in {0/1,1/2,2/3,3/4,4/5,5/7,7/9,9/10,10/11,11/12,12/13}
  \draw (p\i)--(p\j);
\node[extra,label=below:$6$] (p6) at (6,-1) {};
\node[extra,label=below:$8$] (p8) at (8,-1) {};
\draw[blue!65!black] (p5)--(p6) (p7)--(p8);
\draw[thick] (p1) to[bend left=55] node[above] {$C_3$} (p3);
\draw[thick] (p3) to[bend left=40] node[above] {$C_4$} (p7);
\draw[thick] (p9) to[bend left=40] node[above] {$C_5$} (p13);
\end{tikzpicture}
\caption[Mixed dyadic cycle chain with selective leaves]{A chain on fourteen vertices with a shared cut vertex (offset $3$), a bridge from $7$ to $9$, and two selectively attached leaves. The numbers are offsets; reflection handles the opposite starting parity.}
\label{fig:dyadic-mixed-cactus}
\end{figure}

The earlier cyclic-snake corona results~\cite{ArockiamaryVijayalakshmi2023Snakes} attach one leaf at every backbone vertex. In contrast, a long chain of dyadic cycles here can require only one terminal leaf, with the attachment and connecting-path conditions in the next corollary.

\begin{corollary}[Cactus chains with no additional leaves]\label{cor:dyadic-cactus-bare}
Let all $m_i$ have the form $2^{j_i}+1$, with $j_i\ge1$. If adjacent ports are used, all connecting lengths are even (including zero), and the terminal path lengths have opposite parity, the cactus chain itself is uniformly prime, without any additional pendant leaves. In particular a chain of arbitrarily many triangles sharing successive vertices is uniformly prime after attaching a single leaf to one end.
\end{corollary}
\begin{proof}
All the $q_i$ and odd-connector contributions in Theorem~\ref{thm:dyadic-cactus-chain} vanish. Set $m_i=3$, $\ell_i=0$, $r=1$, $s=0$ for the final assertion.
\end{proof}

The chain of the last assertion has order $2k+2$ and exactly one leaf. At least one leaf is necessary for every nontrivial connected uniformly prime graph (Theorem~\ref{uni:thm:degree}). More generally every nonpath graph in Theorem~\ref{thm:dyadic-cactus-chain} has template complexity exactly two, by the one-template characterization in Proposition~\ref{uni:prop:template-one}.

\subsection{Short stems and arbitrary attachment distances}
For a cycle $C_m$ with vertices $v_0,\ldots,v_{m-1}$ in cyclic order, let $1\le d\le\lfloor m/2\rfloor$. Define $A_{m,d}$ for even $m$ by adding paths of length two at $v_0,v_d$; their outer endpoints are its ordered terminals. For odd $m$ define $B_{m,d}$ by adding one terminal leaf at each of $v_0,v_d$ and one further leaf at $v_0$. We require the two terminals to receive the smallest and largest labels of the interval, respectively, for every starting integer.

\begin{proposition}[Odd-cycle terminal obstruction]\label{prop:odd-cycle-terminal-obstruction}
A single odd cycle with two positive-length pendant paths at distinct vertices, and no other vertices, cannot satisfy the prescribed-terminal property with the outer endpoints of those paths.
\end{proposition}
\begin{proof}
Let the cycle have $m$ odd vertices, the two path lengths be $r,s$, and $N=m+r+s$. The vertices receiving even labels must be independent. Their number among cycle vertices is at most $(m-1)/2$ and among the $r$ and $s$ external path vertices at most $\lceil r/2\rceil$ and $\lceil s/2\rceil$. If an odd-length arm ends in an odd label, its contribution is at most $(r-1)/2$ (or $(s-1)/2$), since its final vertex is excluded.

If both lengths are even, start with an even integer: $N$ is odd and the number of even labels is $(N+1)/2$, larger than the upper bound $(N-1)/2$. If precisely one length is odd, $N$ is even. Choose the starting parity for which the terminal of the odd-length arm receives an odd label. The resulting upper bound is $N/2-1$, although $N/2$ even labels are required. If both lengths are odd, $N$ is odd; start with an odd integer, so both terminals receive odd labels. The upper bound is $(N-3)/2$, less than the required $(N-1)/2$. All possibilities are excluded.
\end{proof}

\begin{theorem}[Mixed-cycle terminal gadgets]\label{thm:mixed-cycle-gadgets}
For every even $m$ with $4\le m\le14$ and every $d\in[1,\lfloor m/2\rfloor]$, the graph $A_{m,d}$ satisfies the prescribed-terminal property. For every odd $m$ with $3\le m\le15$ and every such $d$, the graph $B_{m,d}$ satisfies that property. For odd cycles, the third pendant leaf is optimal in the number of extra vertices beyond the two prescribed paths.
\end{theorem}
\begin{proof}
The finite template certificates are described in Appendix Section~\ref{app:mixed-cycle-certificates}. For each graph they give permutations $f$ of the offsets $0,\ldots,n-1$ where $n$ is its order, with the prescribed terminal offsets $0,n-1$. Every residue $a$ modulo $\prod_{p<n}p$ is covered by at least one of the permutations: for every edge $xy$ of that permutation,
\[
 \gcd(a+f(x),|f(y)-f(x)|)=1.
\]
The certificate verification is an exhaustive residue-class check, not a sampling argument. Finite periodicity then gives the terminal property for every positive $a$. The optimality statement follows from Proposition~\ref{prop:odd-cycle-terminal-obstruction}.
\end{proof}

\begin{figure}[htbp]
\centering
\begin{tikzpicture}[font=\small,v/.style={circle,fill=black,inner sep=2pt},term/.style={circle,fill=blue!70!black,inner sep=3pt}]
\begin{scope}[xshift=0cm]
\foreach \i in {0,...,5}{\node[v] (a\i) at (60*\i:1.12) {};}
\draw (a0)--(a1)--(a2)--(a3)--(a4)--(a5)--(a0);
\node[v] (p) at (1.8,0) {};\node[term,label=right:$Q$] (q) at (2.45,0) {};
\node[v] (r) at (-1.8,0) {};\node[term,label=left:$P$] (s) at (-2.45,0) {};
\draw (a0)--(p)--(q) (a3)--(r)--(s);
\node at (0,-1.7) {$A_{6,3}$};
\end{scope}
\begin{scope}[xshift=6.2cm]
\foreach \i in {0,...,6}{\node[v] (b\i) at (180+360*\i/7:1.12) {};}
\draw (b0)--(b1)--(b2)--(b3)--(b4)--(b5)--(b6)--(b0);
\node[term,label=left:$P$] (p2) at (-2.05,.3) {};
\node[v] (extra) at (-1.9,-.65) {};
\node[term,label=right:$Q$] (q2) at (2.03,-.55) {};
\draw (b0)--(p2) (b0)--(extra) (b3)--(q2);
\node at (0,-1.7) {$B_{7,3}$};
\end{scope}
\end{tikzpicture}
\caption[Even- and odd-cycle terminal gadgets]{Two examples of the short-stem gadgets. Blue vertices are the prescribed terminals; the odd-cycle gadget has one additional leaf.}
\label{fig:mixed-cycle-gadgets}
\end{figure}
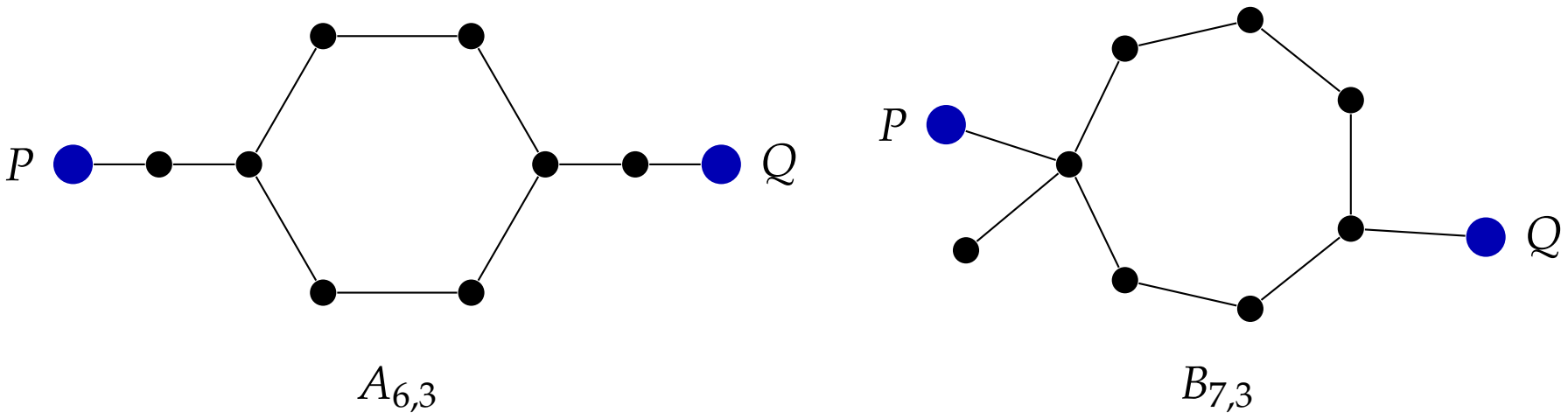

The ordered-terminal condition is invariant under reversing the terminal order. In fact, for any desired start $a$ choose positive $b$ with $b\equiv-a-n+1$ modulo $\prod_{p<n}p$. If $f$ is a valid labeling by the interval starting at $b$, replace a label $b+i$ by $a+n-1-i$. For every prime smaller than $n$ the new label is congruent to the negative of the old one, and all absolute edge differences are unchanged. Hence coprimality is preserved, and the smallest and largest labels are interchanged. In particular, in the odd-cycle gadget we may place the extra leaf at either attachment vertex.

\begin{corollary}[Chains of cycles of lengths three through fifteen]\label{cor:mixed-short-cactus}
Take any sequence of vertex-disjoint cycles of lengths $3\le m_i\le15$, with arbitrary distinct incoming and outgoing attachment vertices. Give each even cycle stems of length two at each attachment vertex and each odd cycle stems of length one and one extra leaf at either attachment vertex. Join successive outer endpoints by paths of arbitrary positive lengths. The resulting cactus is uniformly prime, with its first and last outer endpoints receiving the two extreme labels. Equivalently, the cycle-to-cycle connecting lengths may be chosen arbitrarily subject to the lower bounds five between two even cycles, four between an even and an odd cycle, and three between two odd cycles. Additional terminal-path vertices can be appended arbitrarily.
\end{corollary}
\begin{proof}
Theorem~\ref{thm:mixed-cycle-gadgets} and terminal reversal supply the required property for each gadget. Partition the full interval into successive gadget blocks of their orders and the intervening connecting segments, and label every internal connecting-path vertex by its corresponding label in increasing order. Each joining edge is a unit-difference edge. Terminal extensions are handled by allocating consecutive labels at the two ends. The connector-length statements follow by including the two stems and the positive-length new path between them.
\end{proof}

\subsection{Branching cactus graphs from perfect binary trees}
The preceding constructions have linear chains of cycle blocks. We next give a symbolic construction with branching block structure. It uses the two templates of Theorem~\ref{thm:perfect-binary} directly, without adding any vertices.

Let $B_h$ be the perfect binary tree of height $h$ and write $M=2^{h+1}$. Number its vertices by their one-based inorder index $p(v)\in[1,M-1]$. Let $S$ be the rightmost root-to-leaf path, including both endpoints. For a vertex $v\in S$ of height $t$ (distance to a descendant leaf), its index is $p(v)=M-2^t$. Define a graph $J_h$ on the very same vertices as $B_h$ by the following rules:
\begin{enumerate}
\item If both vertices are outside $S$, join them when their index difference is one, or when both indices are even and the difference is a power of two.
\item Retain every tree edge incident with $S$.
\item Join each pair of siblings that are both internal and for which one sibling belongs to $S$.
\end{enumerate}

\begin{figure}[!htbp]
\centering
\begin{tikzpicture}[x=1cm,y=1cm,font=\small,dot/.style={circle,fill=black,inner sep=2pt},core/.style={circle,fill=blue!65!black,inner sep=2.7pt},leaf/.style={circle,fill=black!65,inner sep=1.8pt},term/.style={circle,fill=teal!70!black,inner sep=2.8pt},num/.style={circle,draw,fill=white,inner sep=1.5pt,minimum size=5.5mm},numblue/.style={num,draw=blue!70!black,fill=blue!9},numred/.style={num,draw=red!65!black,fill=red!8},boxnode/.style={rectangle,rounded corners=2pt,draw,fill=white,inner sep=3pt},blue/.style={blue!65!black,semithick},light/.style={black!60},red/.style={red!65!black,semithick}]
\coordinate (v1) at (-4.620,0.000);
\coordinate (v2) at (-3.960,0.950);
\coordinate (v3) at (-3.300,0.000);
\coordinate (v4) at (-2.640,1.900);
\coordinate (v5) at (-1.980,0.000);
\coordinate (v6) at (-1.320,0.950);
\coordinate (v7) at (-0.660,0.000);
\coordinate (v8) at (0.000,2.850);
\coordinate (v9) at (0.660,0.000);
\coordinate (v10) at (1.320,0.950);
\coordinate (v11) at (1.980,0.000);
\coordinate (v12) at (2.640,1.900);
\coordinate (v13) at (3.300,0.000);
\coordinate (v14) at (3.960,0.950);
\coordinate (v15) at (4.620,0.000);
\draw (v1)--(v2);
\draw (v2)--(v3);
\draw (v2)--(v4);
\draw[blue] (v2) to[bend left=40] (v6);
\draw[blue] (v2) to[bend left=67] (v10);
\draw[blue] (v3)--(v4);
\draw[blue] (v4)--(v5);
\draw (v4)--(v6);
\draw (v4)--(v8);
\draw[blue] (v4) to[bend left=67] (v12);
\draw (v5)--(v6);
\draw (v6)--(v7);
\draw[blue] (v6) to[bend left=40] (v10);
\draw (v8)--(v12);
\draw (v9)--(v10);
\draw (v10)--(v11);
\draw (v10)--(v12);
\draw[blue] (v10) to[bend left=40] (v14);
\draw (v12)--(v14);
\draw (v13)--(v14);
\draw (v14)--(v15);
\node[num] at (v1) {1};
\node[num] at (v2) {2};
\node[num] at (v3) {3};
\node[num] at (v4) {4};
\node[num] at (v5) {5};
\node[num] at (v6) {6};
\node[num] at (v7) {7};
\node[numblue] at (v8) {8};
\node[num] at (v9) {9};
\node[num] at (v10) {10};
\node[num] at (v11) {11};
\node[numblue] at (v12) {12};
\node[num] at (v13) {13};
\node[numblue] at (v14) {14};
\node[numblue] at (v15) {15};
\end{tikzpicture}
\caption[The common-template supergraph $J_3$]{The common-template supergraph $J_3$ on the fifteen inorder positions. Black edges form $B_3$; blue edges are all additional admissible edges. The rightmost spine vertices have pale-blue interiors.}
\label{fig:common-binary-supergraph}
\end{figure}
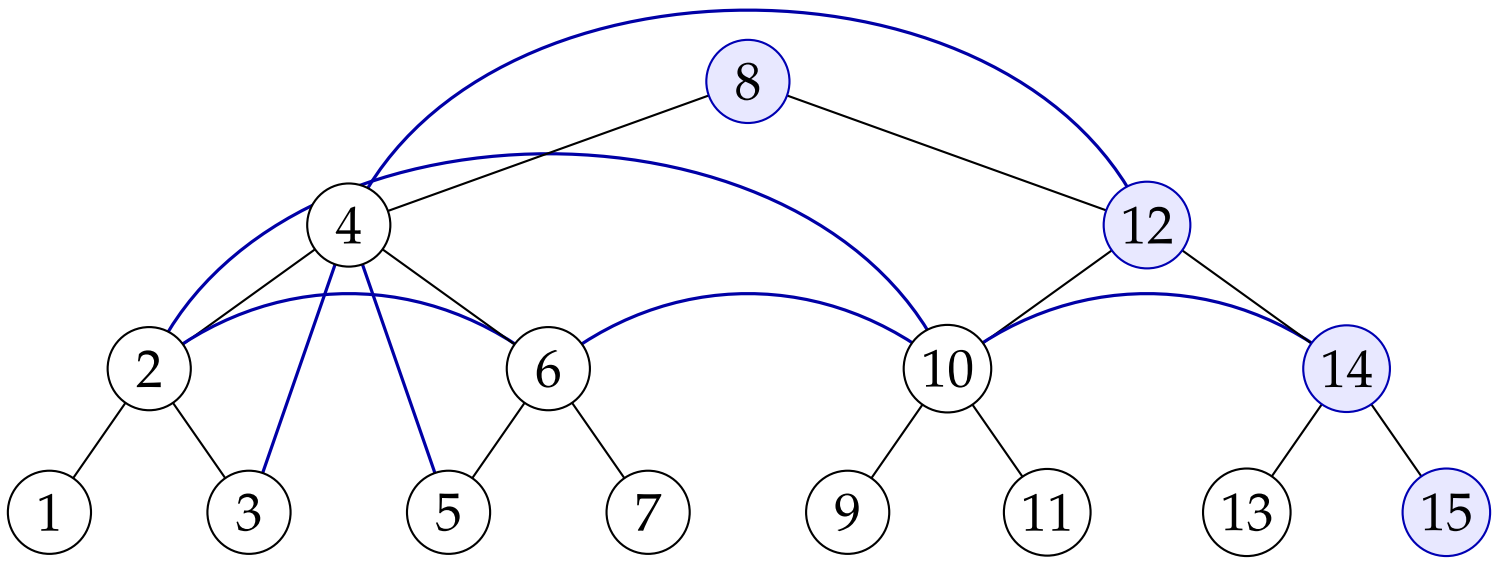

\begin{theorem}[The common-template supergraph of a perfect binary tree]\label{thm:binary-cactus-supergraph}
The graph $J_h$ contains $B_h$ as a spanning tree and is uniformly prime. Moreover, it is the largest graph on that vertex set for which the two specific parity-dependent labelings of Theorem~\ref{thm:perfect-binary} both work. In particular every graph obtained from $B_h$ by adding any subset of the edges in $J_h\setminus B_h$ is uniformly prime.
\end{theorem}
\begin{proof}
For an even start $a$, the template labels $v$ with $a+p(v)-1$. For an odd start its offset $q(v)$ satisfies
\[
 q(v)=\begin{cases}
 p(v),&v\notin S,\\
 M-2^{t+1},&v\in S\text{ has height }t.
 \end{cases}
\]
Indeed, the odd-start recursion assigns a right-subtree root a displacement of $2^t$ from its parent of height $t$. Summing from the original root gives the formula on $S$. The left subtree of a right-spine vertex of height $t\ge1$ uses the even-start inorder construction beginning one above its root's odd-start label. Its indices run from $M-2^{t+1}+1$ to $M-2^t-1$, giving $q=p$ throughout that subtree. These left subtrees partition the complement of $S$.

In any fixed template valid at every start of its prescribed parity, each edge difference must be a power of two: if an odd prime divides the difference, the Chinese remainder theorem gives a start of that parity for which both labels are multiples of that prime. A nonunit power-of-two difference is admissible exactly when both labels are odd. For two vertices outside $S$, the differences equal their inorder-index difference in both templates, and both labels are odd exactly when both indices are even. This gives precisely rule 1, including all tree edges outside $S$.

If two spine vertices have distinct heights $t>s$, their inorder difference is $2^t-2^s$ and their odd-start difference is twice as large. Both are powers of two exactly when $t=s+1$, giving just the consecutive spine edges, which are valid by Theorem~\ref{thm:perfect-binary}.

Finally, let $v$ be on $S$ at height $t$ and $w$ off $S$, with $x=p(w)$. Write $P=M-2^t$ and $Q=M-2^{t+1}$. Both $|x-P|$ and $|x-Q|$ must be positive powers of two. Since $P-Q=2^t$, if $Q<x<P$ the two powers must be equal, giving $x=M-3\cdot2^{t-1}$ for $t\ge1$, the left child of $v$. If $x$ lies outside $[Q,P]$, two positive powers of two whose difference is $2^t$ must be $2^t$ and $2^{t+1}$. The possibilities are $x=M$ (outside the index range) or $x=M-3\cdot2^t$, the left sibling of $v$ when it exists. The endpoints $P,Q$ themselves give no off-spine vertex. The left-child edges are tree edges. For the sibling pair at $t\ge1$ both vertices are internal, so both labelings give odd labels and power-of-two differences; for $t=0$ the sibling pair receives two even labels under the even-start template and is invalid. These are precisely the off-spine to spine edges in rules 2 and 3. Thus both original templates work on all of $J_h$, and no additional edge is compatible with both. Deleting edges preserves each labeling.
\end{proof}

\Needspace{5\baselineskip}
\begin{corollary}[Branching triangle cacti]\label{cor:binary-triangle-cactus}
For $h\ge2$, independently choose any subset of vertices of $B_h$ of height at least two, and join the two children of each chosen vertex. The resulting graph is a uniformly prime cactus on $2^{h+1}-1$ vertices. In particular, choosing all such vertices gives $2^{h-1}-1$ triangles and $2^{h}$ original leaves, with maximum degree at most four.
\end{corollary}
\begin{proof}
Sibling pairs of internal vertices outside $S$ have even inorder indices and difference a power of two; sibling pairs meeting $S$ are included by rule 3. Theorem~\ref{thm:binary-cactus-supergraph} proves uniform primality. The tree path between two siblings consists of exactly the two edges from their parent; these paths for different parents are edge-disjoint. Adding one chord to each such path therefore creates exactly those triangles, with any two sharing at most one vertex. There are $\sum_{j=0}^{h-2}2^j=2^{h-1}-1$ eligible parents when all are chosen. Each vertex gains at most one sibling edge; no leaf gains an edge.
\end{proof}

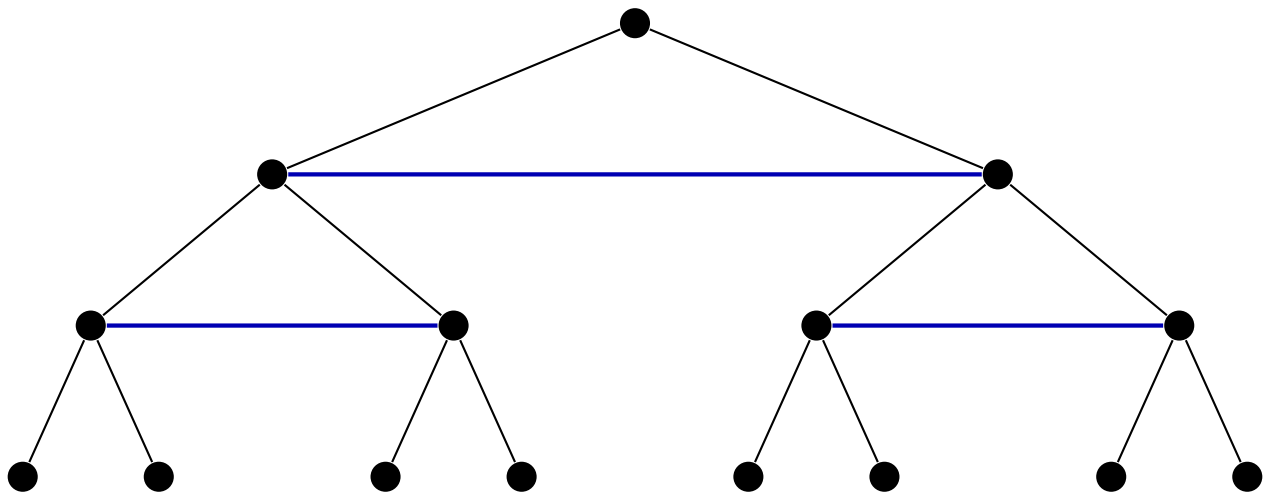
\begin{figure}[htbp]
\centering
\begin{tikzpicture}[x=1cm,y=1cm,v/.style={circle,fill=black,inner sep=2pt},font=\small]
\node[v] (r) at (0,3) {};
\node[v] (a) at (-2.4,2) {};\node[v] (b) at (2.4,2) {};
\node[v] (c) at (-3.6,1) {};\node[v] (d) at (-1.2,1) {};
\node[v] (e) at (1.2,1) {};\node[v] (f) at (3.6,1) {};
\draw (r)--(a)--(c) (a)--(d) (r)--(b)--(e) (b)--(f);
\draw[blue!70!black,thick] (a)--(b) (c)--(d) (e)--(f);
\foreach \v/\x in {c/-3.6,d/-1.2,e/1.2,f/3.6}{
  \node[v] (\v L) at (\x-.45,0) {};\node[v] (\v R) at (\x+.45,0) {};
  \draw (\v)--(\v L) (\v)--(\v R);
}
\end{tikzpicture}
\caption[Branching triangle cactus]{The branching triangle cactus obtained from $B_3$ by adding all three admissible sibling edges (blue). Its eight original leaves are unchanged.}
\label{fig:branching-triangles}
\end{figure}

\begin{corollary}[Branching cacti with prescribed cycle lengths]\label{cor:binary-mixed-cactus}
For any finite list $m_1,\ldots,m_k\ge3$ there is a uniformly prime cactus whose cycles have exactly these lengths, obtained by adding $k$ edges to a perfect binary tree. More precisely, the construction works for every
\[
 h\ge 1+\max_i m_i+\lceil\log_2 k\rceil.
\]
It has $2^{h+1}-1$ vertices and preserves all $2^h$ original leaves.
\end{corollary}
\begin{proof}
In the left subtree of the root choose $k$ pairwise disjoint rooted perfect subtrees of height at least $\max m_i$: they can be chosen among the subtrees rooted at depth $\lceil\log_2 k\rceil$ of that left subtree. In subtree $i$ let $x_i$ be its root, of height $t_i\ge m_i$. Let $y_i$ be its descendant reached by taking one left step and then $m_i-2$ right steps. This path has length $m_i-1$, and the two endpoints are internal, lying off the global right spine. The inorder displacement, obtained by summing the signed child displacements, is
\[
 p(x_i)-p(y_i)
 =2^{t_i-1}-\sum_{j=2}^{m_i-1}2^{t_i-j}
 =2^{t_i-m_i+1}.
\]
Thus $x_iy_i$ is an edge of $J_h$ but not of the tree. Add precisely these $k$ chords. Uniform primality follows from Theorem~\ref{thm:binary-cactus-supergraph}. Their tree paths are in disjoint subtrees. In general a set of added edges to a tree gives a cactus if and only if their fundamental tree paths are pairwise edge-disjoint: a shared tree edge would belong to two distinct fundamental cycles; conversely, when these cycles are edge-disjoint, every cycle is a symmetric difference of fundamental cycles, and a union of two or more of them cannot be a simple cycle. Consequently the cycles in this graph are exactly the $k$ specified fundamental cycles, of lengths $m_i$. No chord is incident with a leaf.
\end{proof}

\begin{figure}[!htbp]
\centering
\begin{tikzpicture}[x=1cm,y=1cm,font=\small,dot/.style={circle,fill=black,inner sep=2pt},core/.style={circle,fill=blue!65!black,inner sep=2.7pt},leaf/.style={circle,fill=black!65,inner sep=1.8pt},term/.style={circle,fill=teal!70!black,inner sep=2.8pt},num/.style={circle,draw,fill=white,inner sep=1.5pt,minimum size=5.5mm},numblue/.style={num,draw=blue!70!black,fill=blue!9},numred/.style={num,draw=red!65!black,fill=red!8},boxnode/.style={rectangle,rounded corners=2pt,draw,fill=white,inner sep=3pt},blue/.style={blue!65!black,semithick},light/.style={black!60},red/.style={red!65!black,semithick}]
\coordinate (r0) at (0.000,2.300);
\coordinate (a0) at (-0.800,1.450);
\coordinate (b0) at (-0.300,0.600);
\coordinate (o0) at (0.800,1.450);
\coordinate (om00) at (-0.650,0.080);
\coordinate (om01) at (0.050,0.080);
\coordinate (r1) at (4.300,2.300);
\coordinate (a1) at (3.500,1.450);
\coordinate (b1) at (4.000,0.600);
\coordinate (o1) at (5.100,1.450);
\coordinate (c1) at (4.520,-0.180);
\coordinate (om10) at (4.170,-0.700);
\coordinate (om11) at (4.870,-0.700);
\draw (r0)--(a0);
\draw (a0)--(b0);
\draw (r0)--(o0);
\draw[blue] (r0) to[bend left=-35] (b0);
\draw[dotted] (b0)--(om00);
\draw[dotted] (b0)--(om01);
\draw (r1)--(a1);
\draw (a1)--(b1);
\draw (r1)--(o1);
\draw (b1)--(c1);
\draw[blue] (r1) to[bend left=-35] (c1);
\draw[dotted] (c1)--(om10);
\draw[dotted] (c1)--(om11);
\node[core] at (r0) {};
\node[dot] at (a0) {};
\node[core] at (b0) {};
\node[dot] at (o0) {};
\node[leaf] at (om00) {};
\node[leaf] at (om01) {};
\node[core] at (r1) {};
\node[dot] at (a1) {};
\node[dot] at (b1) {};
\node[dot] at (o1) {};
\node[core] at (c1) {};
\node[leaf] at (om10) {};
\node[leaf] at (om11) {};
\node at (0.000,-1.030) {$C_3$};
\node at (4.300,-1.030) {$C_4$};
\end{tikzpicture}
\caption[Binary-tree chords closing cycles of different lengths]{Two disjoint rooted subtrees in the left half of a perfect binary tree, with chords closing a triangle and a quadrilateral. The chord endpoints are internal vertices. Gray dotted rays indicate omitted descendant subtrees; the full construction retains all perfect-tree vertices and edges.}
\label{fig:mixed-binary-chords}
\end{figure}
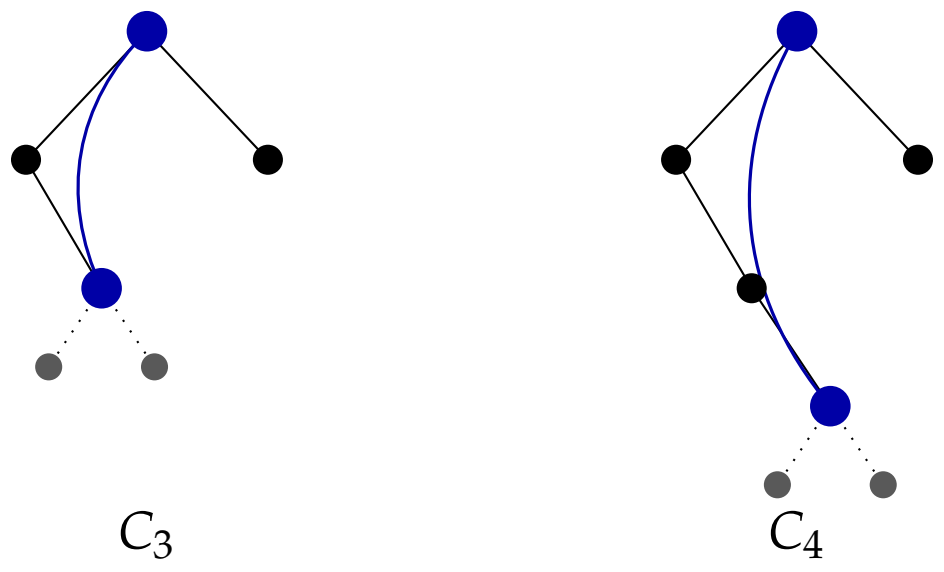

Unlike the chain constructions, these graphs need not possess a path traversing all their cycle blocks. The freedom to select chords in disjoint regions of a perfect binary tree gives branching families as well as arbitrary prescribed individual cycle lengths.

\renewcommand{\partroadmap}{%
\label{nav:part:pendant}\label{nav:part:extensions}\label{nav:part:operations}
  \begin{minipage}{0.83\textwidth}
  \centering
  {\small\sffamily\bfseries\color{CoverTeal} Chapters in this part\par}
  \vspace{8pt}
  \renewcommand{\arraystretch}{1.02}
  \begin{tabular}{@{}>{\color{CoverTeal}\bfseries}r p{0.70\textwidth}@{}}
\ref{nav:chap:augmentation} & \hyperref[nav:chap:augmentation]{Pendant-path augmentation} \\[3pt]
\ref{nav:chap:induced-extension} & \hyperref[nav:chap:induced-extension]{Universal induced extensions} \\[3pt]
\ref{nav:chap:refined-extension} & \hyperref[nav:chap:refined-extension]{Color-sensitive and sparse extensions} \\[3pt]
\ref{nav:chap:two-terminal} & \hyperref[nav:chap:two-terminal]{Two-terminal graphs and concatenation} \\[3pt]
  \end{tabular}
  \end{minipage}}
\part{Augmentation and induced extensions}

\chapter{Pendant-path augmentation}\label{nav:chap:augmentation}

\section{Pendant-path augmentation and complete graphs}\label{nav:sec:augmentation}\label{sec:augmentation}
\begin{definition}[Pendant-path augmentation and induced-extension cost]\label{def:augmentation}
For a connected graph $G$, let $\eta(G)$ be the minimum number of positive-length pendant paths, attached at vertices of $G$ with mutually disjoint new vertices, needed to obtain a uniformly prime graph. Let $\mu(G)$ be the minimum number of new vertices in a connected uniformly prime graph containing $G$ as an induced subgraph. A minimum over an empty family is interpreted as infinity. In particular, $\eta(G)=0$ precisely when $G$ is uniformly prime.
\end{definition}

\begin{theorem}[Pendant-path deficit]\label{thm:pendant-deficit}
Let $G$ have order $n$, and attach paths of lengths $t_1,\ldots,t_q$ to its vertices. Put $T=\sum_i t_i$ and let $o$ count the odd lengths. If the resulting graph is uniformly prime, then
\[
o\ge n-2\alpha(G)+((n+T)\bmod 2).
\]
Consequently $\eta(G)\ge\max\{0,n-2\alpha(G)\}$; if $\delta(G)\ge2$, the lower bound can be strengthened to $\max\{1,n-2\alpha(G)\}$.
\end{theorem}
\begin{proof}
An independent set in the extension has size at most $\alpha(G)+\sum_i\lceil t_i/2\rceil=\alpha(G)+(T+o)/2$. Apply Theorem~\ref{uni:thm:alpha} to the extension. The minimum-degree obstruction gives the additional bound when $\delta(G)\ge2$.
\end{proof}
\begin{corollary}
If $\alpha(G)<\lfloor n/2\rfloor$, no single pendant path, regardless of length or attachment vertex, makes $G$ uniformly prime. If $m$ vertex-disjoint odd cycles cover all but $b$ vertices of $G$, at least $m-b$ odd-length pendant paths are necessary. In particular, a chain consisting of $m$ vertex-disjoint odd cycles joined by single bridging edges, with no extra vertices, cannot be made uniformly prime by fewer than $m$ pendant paths.
\end{corollary}
\begin{proof}
The first assertion follows since $n-2\alpha(G)\ge2$. Each odd cycle of length $2r+1$ contributes at most $r$ vertices to an independent set, giving $n-2\alpha(G)\ge m-b$. Apply Theorem~\ref{thm:pendant-deficit}.
\end{proof}
\begin{theorem}[Clique obstruction]\label{thm:aug-clique}
If a uniformly prime graph of order $N$ contains $K_n$, then $N\ge p_n-1$, where $p_n$ is the $n$th prime. Moreover, $N\ge2n-2$.
\end{theorem}
\begin{proof}
In the interval $[2,N+1]$, each integer has a prime divisor at most $N+1$. Pairwise coprime integers have distinct least prime divisors, so $n\le\pi(N+1)$. Also an independent set meets the clique in at most one vertex, giving $\lceil N/2\rceil\le N-n+1$ and hence $N\ge2n-2$.
\end{proof}
Thus $\mu(K_n)\ge\max\{n-2,p_n-1-n\}$ and $\eta(K_n)\ge n-2$. In particular, the lower bound on the augmented order grows as $(1-o(1))n\log n$. The much stronger asymptotic lower bound from the prime-cover theorem is given in Corollary~\ref{cor:clique-mu-polynomial}.

\begin{theorem}\label{thm:small-clique-augmentation}
For $n=3,4,5$ one has $\eta(K_n)=n-2$. Furthermore,
\[
\mu(K_3)=1,\qquad \mu(K_4)=2,\qquad \mu(K_5)=5.
\]
The respective constructions attach paths of lengths $(1)$, $(1,1)$ and $(1,1,3)$ at distinct clique vertices.
\end{theorem}
\begin{proof}
The lower bounds follow from Theorems~\ref{thm:pendant-deficit} and~\ref{thm:aug-clique}. For $K_3$, use three consecutive labels beginning with an odd integer at one end of a four-label interval, and attach the remaining label to the adjacent endpoint of that triple.

For $K_4$, first let $a$ be odd. Use the three odd labels $a,a+2,a+4$ on the clique. If $3\nmid a+1$, use $a+1$ as the fourth clique label and attach $a+3,a+5$ to $a+2,a+4$, respectively. Otherwise use $a+3$ as the fourth clique label and attach $a+1,a+5$ to $a,a+4$, respectively. The three odd labels have pairwise differences two or four; the fourth label has differences one or three from them, with the difference-three pair coprime by the choice of fourth label. The pendant edges are consecutive. For even $a$, apply the same formulas to the odd integer $-a-5$ and negate every label. The formulas remain valid for negative integers by the same difference and divisibility arguments, and negation gives precisely $[a,a+5]$.

For $K_5$, the graph has order ten. The following exhaustive verifier checks all $210$ residue classes, which suffice by Theorem~\ref{uni:thm:period}. It enumerates the five clique labels, the five remaining labels in the order of the two single leaves followed by the three vertices of the longer path, and the three distinct attachment labels. All assertions pass.
\begin{verbatim}
from itertools import combinations, permutations
from math import gcd

def witness(a):
    V = set(range(a, a+10))
    for C in combinations(sorted(V), 5):
        if not all(gcd(x,y)==1 for x,y in combinations(C,2)):
            continue
        for r in permutations(sorted(V-set(C))):
            if gcd(r[2],r[3])!=1 or gcd(r[3],r[4])!=1:
                continue
            for u,v,w in permutations(C,3):
                if all(gcd(x,y)==1 for x,y in
                       [(u,r[0]),(v,r[1]),(w,r[2])]):
                    return True
    return False
assert all(witness(a) for a in range(1,211))
\end{verbatim}
The search tests exactly the edges of the specified graph, so each successful test gives a bijective coprime labeling. Periodicity completes the proof.
\end{proof}
\begin{figure}[ht]
\centering
\begin{tikzpicture}[scale=.85,dot/.style={circle,fill=black,inner sep=2pt}]
\foreach \n/\shift in {3/0,4/4.5,5/9}{
\begin{scope}[xshift=\shift cm]
\foreach \i in {1,...,\n}{\coordinate (v\i) at ({90+360*(\i-1)/\n}:1);}
\foreach \i in {1,...,\n}{\foreach \j in {1,...,\n}{\ifnum\i<\j\draw (v\i)--(v\j);\fi}}
\foreach \i in {1,...,\n}{\node[dot] at (v\i) {};}
\pgfmathtruncatemacro{\q}{\n-2}
\foreach \i in {1,...,\q}{\draw (v\i)--({90+360*(\i-1)/\n}:1.5) node[dot] {};}
\ifnum\n=5\draw ({90+360*2/5}:1.5)--({90+360*2/5}:2) node[dot] {}--({90+360*2/5}:2.5) node[dot] {};\fi
\node at (0,-2.1) {$K_{\n}$};
\end{scope}}
\end{tikzpicture}
\caption[Minimal augmentations of $K_3,K_4,K_5$]{Minimum vertex augmentations of $K_3,K_4,K_5$ by pendant paths.}\label{fig:clique-augmentation}
\end{figure}
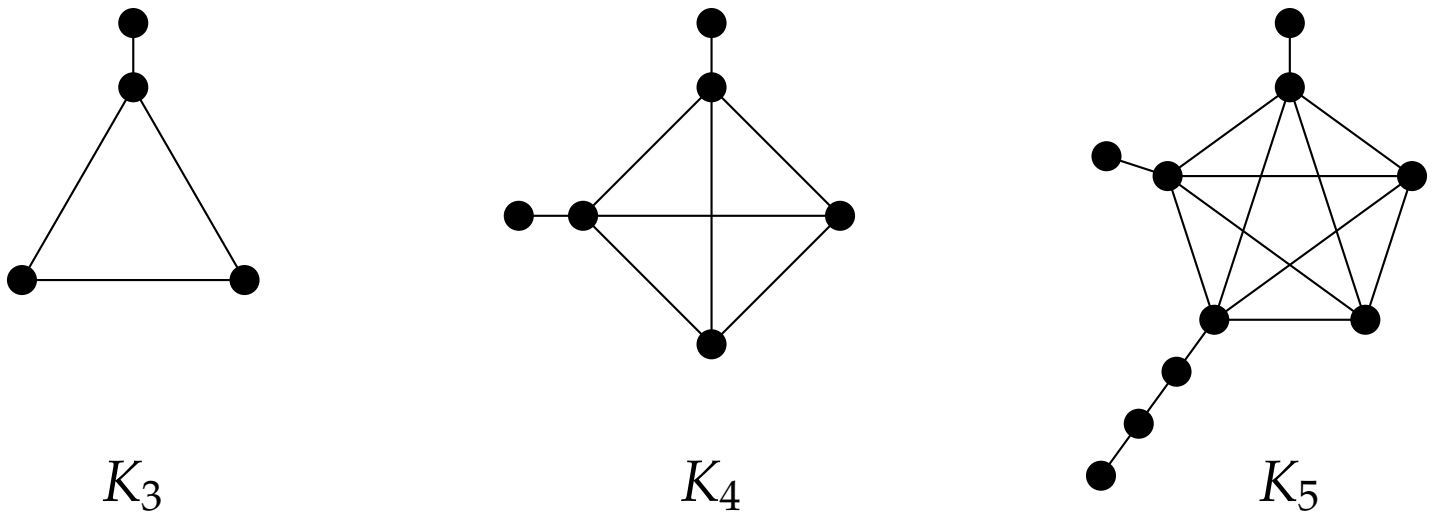

For the graph obtained by attaching a path of common length $t$ to every vertex of $K_n$ ($n\ge3$), uniform primality requires $t$ odd and $n(t+1)\ge p_n-1$. Indeed, even $t$ gives independence number at most $1+nt/2$, which is strictly below $\lceil n(t+1)/2\rceil$. For $n=3$ and $t=2^s-1$ ($s\ge1$), the graph is uniformly prime: partition the interval into three blocks of length $2^s$, assign their odd endpoints to the triangle, and label each attached path consecutively within its block. The triangle differences are $2^s$ or $2^{s+1}$. The same argument works for any graph admitting an offset enumeration with power-of-two edge differences. The remaining odd lengths for the triangle are not settled by this argument.

\section{A universal pendant-path augmentation theorem}\label{nav:sec:pendant-theorem}
Theorem~\ref{thm:general-long-pendant} applies when the original graph is already uniformly prime and permits augmentation at any one prescribed vertex. Here the original connected graph need not be uniformly prime, and we instead minimize the number of pendant paths required.

\label{sec:universal-pendant}
We now show that pendant paths alone suffice for every finite connected graph. The construction uses one long path and otherwise only individual pendant leaves, and improves the general upper bound to within one of the known lower bound for complete graphs.

\begin{figure}[!htbp]
\centering
\begin{tikzpicture}[x=1cm,y=1cm,font=\small,dot/.style={circle,fill=black,inner sep=2pt},core/.style={circle,fill=blue!65!black,inner sep=2.7pt},leaf/.style={circle,fill=black!65,inner sep=1.8pt},term/.style={circle,fill=teal!70!black,inner sep=2.8pt},num/.style={circle,draw,fill=white,inner sep=1.5pt,minimum size=5.5mm},numblue/.style={num,draw=blue!70!black,fill=blue!9},numred/.style={num,draw=red!65!black,fill=red!8},boxnode/.style={rectangle,rounded corners=2pt,draw,fill=white,inner sep=3pt},blue/.style={blue!65!black,semithick},light/.style={black!60},red/.style={red!65!black,semithick}]
\coordinate (c0) at (0.707,0.707);
\coordinate (c1) at (-0.707,0.707);
\coordinate (c2) at (-0.707,-0.707);
\coordinate (c3) at (0.707,-0.707);
\coordinate (f10) at (-1.273,1.273);
\coordinate (f20) at (-1.273,-1.273);
\coordinate (a) at (1.650,1.200);
\coordinate (b) at (2.450,1.200);
\coordinate (end) at (4.000,1.200);
\draw[blue] (c0)--(c1);
\draw[blue] (c0)--(c2);
\draw[blue] (c0)--(c3);
\draw[blue] (c1)--(c2);
\draw[blue] (c1)--(c3);
\draw[blue] (c2)--(c3);
\draw[light] (c1)--(f10);
\draw[light] (c2)--(f20);
\draw (c0)--(a);
\draw (a)--(b);
\draw[dotted] (b)--(end);
\node[core] at (c0) {};
\node[core] at (c1) {};
\node[core] at (c2) {};
\node[core] at (c3) {};
\node[leaf] at (f10) {};
\node[leaf] at (f20) {};
\node[leaf] at (a) {};
\node[leaf] at (b) {};
\node[leaf] at (end) {};
\node at (2.900,1.600) {long path};
\node at (1.350,-1.100) {no attachment};
\end{tikzpicture}
\caption[Universal pendant-path augmentation]{Shape of the universal pendant-path augmentation for a $K_4$ core. Two vertices have one leaf each, one has no attachment, and one supports the long path. The dotted segment suppresses intermediate path vertices.}
\label{fig:universal-pendant-shape}
\end{figure}
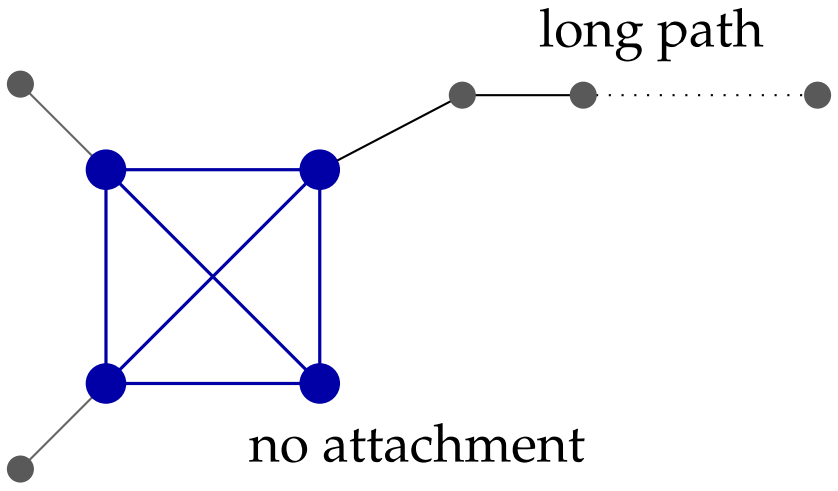

\begin{theorem}[Universal pendant-path augmentation]\label{thm:universal-pendant}
Let $G$ be any finite connected graph of order $n\ge3$. For every sufficiently large even integer $N$, attach a pendant path of length $N-2n+2$ at one vertex of $G$, a single pendant leaf at each of $n-2$ other vertices, and nothing at the remaining vertex. The resulting graph is uniformly prime of order $N$. In particular,
\[
 \eta(G)\le n-1,\qquad n-2\le\eta(K_n)\le n-1.
\]
One may take the threshold for $N$ to be $\exp(O(n^2))$.
\end{theorem}
\begin{proof}
By the spanning-subgraph principle it suffices to prove the statement for $G=K_n$: the same attachments at the corresponding vertices give a uniformly prime spanning subgraph for any $G$ on that vertex set. Put $r=n-2$ and let $P$ be the product of all primes greater than three that divide at least one of the integers
\[
 2^{2i}-1,\quad 2^{2i+1}-1,\qquad 1\le i\le r.
\]
If there are no such primes, take $P=1$. Fix any even order
\[
 N\ge 3P\,2^{2r+1}+4.
\]
This ensures that $N-2n+2$ is a positive even integer. Also $\log P\le\sum_{i=1}^r(4i+1)\log 2=O(n^2)$, proving the bound on the threshold.

Let $I$ be any interval of $N$ consecutive positive integers. Because $N$ is even, exactly one endpoint is odd. Denote that endpoint by $x$ and write the labels in directed order as
\[
 x,x+\sigma,x+2\sigma,\ldots,x+(N-1)\sigma,
 \qquad \sigma\in\{-1,1\}.
\]
We assign $x$ to the clique vertex supporting the long path. We construct a coprime clique of labels consisting of $x$, one even label $y$ for the vertex without an attachment, and $r$ odd labels $z_i$ for the leaf-supporting vertices.

Let $B_0$ be the product of the primes dividing $P$ that do not divide $x$. Define the odd integer $B$ by
\[
 B=\begin{cases}3B_0,&x\equiv-\sigma\pmod3,\\B_0,&\text{otherwise}.\end{cases}
\]
Thus $\gcd(B,x)=1$ and $1\le B\le3P$. Choose $\theta\in\{0,1\}$ as follows. If $3\mid B$, take $\theta=0$. Otherwise $x\not\equiv-\sigma\pmod3$, so $-1-\sigma x$ is a nonzero residue modulo three. Since $B$ is coprime to three, there is a unique $\theta\in\{0,1\}$ satisfying $B2^\theta\equiv-1-\sigma x\pmod3$. Set
\[
 y=x+\sigma B,\qquad z_i=x+\sigma B\,2^{2i+\theta}\quad(1\le i\le r).
\]
The label $y$ is even, all $z_i$ are odd, and in both cases
\[
 z_i\equiv-\sigma\pmod3\quad(1\le i\le r),
\]
since $2^{2i}\equiv1\pmod3$. All these labels belong to $I$ by the bound on $N$, and are distinct.

We verify that these $n$ labels are pairwise coprime. First, $\gcd(x,y)=\gcd(x,z_i)=1$ because $x$ is odd and coprime to $B$. A prime dividing two distinct labels among $y,z_1,\ldots,z_r$ must divide their difference, which has the form $B(2^{2i+\theta}-1)$ for a pair $y,z_i$, or $B2^{2i+\theta}(2^{2(j-i)}-1)$ for a pair $z_i,z_j$ with $i<j$. The prime cannot be two because there is only one even label. It cannot be three because all $z_i$ are nonzero modulo three. Any other common prime $p$ either divides $B$, in which case both labels are congruent to the nonzero residue $x$ modulo $p$, or divides $P$ but not $B$. In the latter case $p\mid x$ by the definition of $B_0$, and both relevant offsets are a nonzero multiple of $B$ times a power of two (including exponent zero), so both labels are nonzero modulo $p$. Both possibilities contradict common divisibility. This proves the clique coprimality.

Give the leaf at $z_i$ the label $z_i+\sigma$. The two labels form a consecutive pair in the directed order. All such pairs are disjoint, are separated from one another by retained labels, and are separated from the singleton $y$: their starting offset positions are $B2^{2i+\theta}$, multiples of four with consecutive chosen positions differing by at least $12B$, and the first such position is at least $4B>B+1$. The bound on $N$ also ensures that the last chosen pair has both a predecessor and a successor in the original interval. Remove the core labels $x,y,z_i$ and the $r$ leaf labels $z_i+\sigma$ from the interval. Assign every remaining label in its directed order to the successive vertices of the long path attached at $x$. There are exactly $N-2-2r=N-2n+2$ such labels.

It remains to check the long-path edges. Consecutive retained labels are consecutive integers except where a singleton or one of the separated pairs was removed. Across the removed even singleton $y$, its two neighbor labels are odd and differ by two, hence are coprime. This also covers the first edge of the long path when $B=1$: in that case the first retained label is $x+2\sigma$, which is coprime to the odd label $x$. Otherwise the first retained label is $x+\sigma$, consecutive to $x$. Across a removed pair $z_i,z_i+\sigma$, the retained neighbor labels are $z_i-\sigma$ and $z_i+2\sigma$, with absolute difference three. Since $z_i\equiv-\sigma\pmod3$, neither is divisible by three, and their gcd is one. All other path edges have difference one. Each label has therefore been used exactly once and all graph edges have coprime endpoint labels. The interval was arbitrary, proving uniform primality.

The lower bound for $\eta(K_n)$ is Theorem~\ref{thm:pendant-deficit}, since $\alpha(K_n)=1$.
\end{proof}

\begin{corollary}
For every $n\ge3$, the maximum of $\eta(G)$ over connected graphs $G$ of order $n$ equals $\eta(K_n)$ and belongs to $\{n-2,n-1\}$. Every such graph admits a uniformly prime extension by at most one pendant path at each original vertex, preserving all original cycles and with maximum degree at most $\max\{2,\Delta(G)+1\}$.
\end{corollary}
\begin{proof}
If $G$ is connected on the vertex set of $K_n$, then any pendant-path extension of $K_n$ gives a spanning-supergraph certificate for the identical extension of $G$. Hence $\eta(G)\le\eta(K_n)$, and $K_n$ attains the maximum. The numerical bounds and the structural assertions follow from Theorem~\ref{thm:universal-pendant}: the added paths meet the original graph only at their respective roots, each root gains at most one neighbor, and every newly added vertex has degree at most two. The cases of connected graphs of order one or two are already uniformly prime.
\end{proof}

If a path at every original vertex is desired, the same construction with $r=n-1$ odd labels $z_i$, omitting the even singleton $y$, gives one long path of length $N-2n+1$ and $n-1$ single leaves for every sufficiently large even $N$. The clique coprimality proof remains valid for this subset of the constructed labels, and the only gaps in the long path are the separated removed pairs. Thus even the requirement of exactly one positive-length pendant path at each vertex can always be met.

This resolves the finiteness question for all connected graphs. The sharp number of paths is determined in Section~\ref{nav:sec:exact-pendant}. Notice that Theorem~\ref{thm:universal-pendant} produces actual pendant-path extensions, whereas the much smaller polynomial-order extensions in Theorem~\ref{thm:polynomial-extension} allow an attached tree at one vertex. These are distinct quantitative questions.

\begin{theorem}[Four pendant paths suffice for $K_6$]\label{thm:K6-four-paths}
One has $\eta(K_6)=4$. A uniformly prime augmentation is obtained by attaching a path of length nine at one vertex of $K_6$, and a single pendant leaf at each of three other distinct vertices, leaving the remaining two vertices unchanged. Its order is eighteen. In particular $\mu(K_6)\le12$, and every connected graph of order six can be made uniformly prime using at most four pendant paths.
\end{theorem}
\begin{proof}
The lower bound $\eta(K_6)\ge4$ is Theorem~\ref{thm:pendant-deficit}. We give a complete finite-period certificate for the stated single fixed host. Number its clique vertices $0,\ldots,5$, its length-nine path $0,6,7,\ldots,14$, and its three remaining pendant edges $(1,15)$, $(2,16)$, $(3,17)$. The period is $P_{18}=2\cdot3\cdot5\cdot7\cdot11\cdot13\cdot17=510510$ by Theorem~\ref{uni:thm:period}.

For each start $a=1,\ldots,510510$, the exact generator \texttt{generate\_k6\_four\_paths.cpp} enumerates six-element coprime cliques of offsets, with five odd labels and one even label, and tests the four attachments in order, selecting distinct odd clique roots. It extends each path by unused coprime labels of alternating parity, backtracking when necessary. For every start this succeeds. The resulting binary file \texttt{k6\_four\_paths\_certificate.bin} has one row of eighteen one-byte offsets per start, in the fixed vertex order above, for a total of $9189180$ bytes. All rows are checked independently by \texttt{verify\_k6\_four\_paths.py}: it tests that the offsets are a permutation of $0,\ldots,17$ and directly evaluates all 27 edge gcds for each start, totaling $13783770$ edge checks. Thus it proves the claim without relying on search performance or completeness. Periodicity extends these bijective coprime labelings to every positive interval start. The host uses four paths, proving equality. The induced extension cost assertion follows from its order, and spanning-subgraph closure gives the same upper bound on the number of paths for every connected six-vertex graph.
\end{proof}

This gives explicit small hosts attaining the path-count bound for $3\le n\le6$. In particular the eighteen-vertex construction for $K_6$ remains a useful finite benchmark even in light of the general theorem below; it does not assert that order eighteen is the minimum order of an unrestricted uniformly prime induced extension of $K_6$.

\section{The exact universal pendant-path number}\label{nav:sec:exact-pendant}
To attain the independence lower bound for complete graphs, two clique vertices must be left without pendant paths. A useful device is to label those two vertices by a consecutive odd--even pair, while choosing the other clique labels in disjoint intervals. We first establish an arithmetic selection statement which simultaneously controls the two labels of such a pair.

\begin{lemma}[A consecutive pair and coprime distinguished representatives]\label{lem:consecutive-pair-selection}
Fix a positive integer $r$, $\kappa>0$, and a nonnegative integer $b_0$. For all sufficiently large $N$, let $I$ be an interval of $N$ consecutive positive integers containing pairwise disjoint subintervals $J_0,J_1,\ldots,J_r$, each of length at least $\kappa N$. From each $J_i$, $1\le i\le r$, at most $b_0$ prescribed integers may be excluded. There exist consecutive integers $z,z+1\in J_0$ and integers $y_i\in J_i$ outside the corresponding exclusions such that the $r+2$ integers $z,z+1,y_1,\ldots,y_r$ are pairwise coprime and
\[
 z\equiv3\pmod6,\qquad y_i\equiv1\pmod6\quad(1\le i\le r).
\]
The sufficiently large threshold is uniform in the translation, the subintervals and the exclusions.
\end{lemma}
\begin{proof}
Let $Y\ge5$ be fixed for the moment. Call $y_i$ eligible if it has the indicated residue modulo six, avoids the prescribed exclusions, and no prime $5\le p\le Y$ divides it. Call $z$ eligible if it has the indicated residue, $z+1$ is still in $J_0$, and neither $z$ nor $z+1$ is divisible by a prime $5\le p\le Y$. The respective densities before the bounded exclusions are
\[
 d_1=\frac16\prod_{5\le p\le Y}(1-1/p),\qquad
 d_2=\frac16\prod_{5\le p\le Y}(1-2/p),
\]
where the products are over primes. These are exact by the Chinese remainder theorem with period $M_Y=\prod_{p\le Y}p$. Mertens' theorem gives $d_1\asymp1/\log Y$ and $d_2\asymp1/(\log Y)^2$, since the product of the ratios $(1-2/p)/(1-1/p)^2=1-1/(p-1)^2$ converges to a positive limit. Thus, for sufficiently large $N$ with $Y$ fixed, every candidate set has size at least $c\kappa N/(\log Y)^2$ for an absolute $c>0$. Indeed, counting complete periods leaves error at most $O(M_Y)$ in any subinterval, and the excluded labels and the last possible position of the consecutive pair cost only $O(b_0+1)$ candidates.

Choose one eligible integer from each candidate set independently and uniformly. No prime at most $Y$ can be common to two of the resulting $r+2$ labels: the congruences modulo six handle two and three, and eligibility handles primes from five to $Y$. Also $z,z+1$ are coprime. A prime $p>Y$ dividing two other chosen labels must be less than $N$, since the labels are distinct and belong to $I$. For any two kinds of labels associated with distinct candidate sets, the number of candidate pairs both divisible by $p$ is at most $(N/p+1)^2$; this applies to the label $z+1$ as well, since the map $z\mapsto z+1$ is injective. Summing over primes, or more crudely all integers in this range, gives
\[
 \sum_{Y<p<N}(N/p+1)^2
 \le \frac{N^2}{\lfloor Y\rfloor}+O(N\log(2N)).
\]
Consequently for fixed $Y$ and all sufficiently large $N$, the probability that some pair is not coprime is at most $C(r+2)^2\kappa^{-2}(\log Y)^4/Y$, with an absolute constant $C$. Choose $Y$ large enough, in terms of $r,\kappa$, that this is less than one, and then choose $N$ sufficiently large to obtain the candidate and tail estimates above. At least one choice has no conflict, proving the lemma.
\end{proof}

\begin{theorem}[Exact pendant-path augmentation for complete graphs]\label{thm:exact-pendant}
Let $n\ge3$. For every sufficiently large even order $N$, there is a uniformly prime graph of order $N$ obtained from $K_n$ by attaching exactly $n-2$ odd-length pendant paths at distinct clique vertices, with the two remaining clique vertices receiving no attachments. In particular,
\[
 \eta(K_n)=n-2\qquad(n\ge3).
\]
The maximum of $\eta(G)$ over connected graphs $G$ of order $n$ is therefore exactly $n-2$. The upper construction preserves all cycles of $G$ and increases the degree of each original vertex by at most one. A sufficient threshold for $N$ can be taken of doubly exponential order in $n$, that is, $\exp(\exp(O(n)))$.
\end{theorem}
\begin{proof}
Put $r=n-2$. For any sufficiently large even $N$, choose an integer $E$ so that, on setting
\[
 u_i=2^{2(E+i)}\quad(1\le i\le r),\qquad
 k=2^{E+r+2},
\]
we have $2u_r\le N<8u_r$. The consecutive choices of $E$ give exactly these successive ranges. Set $B_0=2$, $B_i=2u_i$ for $1\le i<r$, and $B_r=N$. Write
\[
 L_i=B_i-B_{i-1}\quad(1\le i\le r).
\]
Each $L_i$ is positive and even, and $\sum_iL_i=N-2$. Our fixed graph is $K_n$ with one path of length $L_i-1$ at each of $r$ distinct vertices, and no attachment at the other two vertices. Its order is $n+\sum_i(L_i-1)=N$. The lengths depend on $N,n$, but not on the starting label.

For sufficiently large $E$ (with $r$ fixed), $k$ is even, $k\ge12$, $k<N$, and $u_1/k\to\infty$. The odd primorial $Q_k$ of Chapter~\ref{nav:chap:unicyclic} satisfies $Q_k>2k^2=32u_r>N$ by~\eqref{eq:tadpole-primorial}. Hence there is at most one multiple of $Q_k$ in any interval of $N$ consecutive labels. Call this label exceptional if it exists. By reflecting the label interval and, if necessary, translating the reflected interval by a multiple of the primorial period $\Pi_{<N}$, it suffices to treat an interval $I=[a,a+N-1]$ with $a$ odd and positive. Such a translation preserves coprimality of distinct labels, since any common prime divides their difference and is less than $N$; negation also preserves coprimality.

We shall use the following consequence of Lemma~\ref{lem:directed-central-path}. If $[b,c]$ has odd lower endpoint and even upper endpoint, $Q_k\nmid b$, and an odd label $y$ satisfies
\[
 \min(y-b,c-y)\ge2k,\qquad Q_k\nmid y+1,
\]
then, as long as $c-b<Q_k$, it has a coprime Hamiltonian path from $y$ to $c$. This is the reflected form of that lemma. The path alternates parities: it contains equally many odd and even labels, starts odd and ends even, and no edge joins two even labels. Equivalently, this is the odd-prime-jump case of the lemma's construction.

\emph{Case 1: $Q_k\mid a$.} Assign the two bare clique vertices the consecutive labels $a,a+1$. Partition the rest of $I$ into the $r$ even blocks
\[
 [a+B_{i-1},a+B_i-1]\qquad(1\le i\le r).
\]
Give the $i$th path-supporting clique vertex the label $y_i=a+u_i$. These $r+2$ clique labels are pairwise coprime. Indeed, all $y_i$ are odd and their differences from $a$ are powers of two. If an odd prime divides $u_i-1$ then it divides one of $2^{E+i}-1$ and $2^{E+i}+1$, so it is less than $k$ and divides $a$. It cannot also divide $a+1$. This proves coprimality between $a+1$ and every $y_i$. Similarly, for $j>i$, the difference $u_j-u_i$ has odd part $2^{2(j-i)}-1<k$ for large $E$. An odd prime dividing that difference divides $a$ but not the power of two $u_i$, so it cannot divide $y_i$. This proves the remaining clique conditions.

Each block starts odd and ends even. Its lower endpoint and $y_i+1$ are not exceptional, because they are distinct from the unique exceptional label $a$. For $i=1$ the lower margin is $u_1-2$; for $i>1$ it is $u_i/2$. In every case the upper margin is at least $u_i-1$. All margins exceed $2k$ for large $E$. The reflected directed-path lemma thus labels the $i$th root and its $L_i-1$ pendant vertices bijectively by the entire block, starting at $y_i$. Together with the two bare labels these are the required labelings of the fixed host.

\emph{Case 2: $Q_k\nmid a$.} Use blocks of lengths $M_1=L_1+2$ and $M_i=L_i$ for $2\le i\le r$, again of total length $N$. The first kind of block will accommodate its own root and pendant path and the two bare clique vertices. Consider arranging the blocks in order $1,2,\ldots,r$, or in the reverse order. Every internal block start in the first arrangement has offset $B_i$ for some $i<r$, hence at most $N/4$; every internal block start in the reverse arrangement has offset $N-B_i$, hence at least $3N/4$. The two sets of internal starts are disjoint (both are empty if $r=1$), and the common initial label $a$ is not exceptional. Since there is at most one exceptional label, some arrangement has no exceptional lower block endpoint. Every block starts odd and ends even.

In each ordinary block of length $M_i$ ($i\ge2$), choose a prospective root subinterval between relative offsets $M_i/3$ and $2M_i/3$. In the special block of length $M_1$, choose the prospective root subinterval between offsets $M_1/4$ and $M_1/3$, and the prospective bare-pair subinterval between offsets $2M_1/3$ and $3M_1/4$, rounding inward to integer offsets. These $r+1$ subintervals are pairwise disjoint. Their lengths are at least $\kappa N$ for $\kappa=4^{-r}/24$ when $E$ is sufficiently large: every block has length at least $2u_1$ and $N<8u_r$, and the shortest chosen subinterval has relative length $1/12$, up to rounding. Exclude a prospective root $y$ if $Q_k\mid y+1$; in each subinterval this excludes at most one value. Apply Lemma~\ref{lem:consecutive-pair-selection} with $b_0=1$. It supplies mutually coprime clique labels $y_1,\ldots,y_r,z,z+1$, with all roots odd and $z\equiv3\pmod6$.

For each ordinary block, the root is central with both margins at least $2k$ for large $E$, its lower endpoint is not exceptional, and $Q_k\nmid y_i+1$. The reflected directed-path lemma labels the whole block as a path starting at its selected root. For the special block, write it as $[b,c]$ and remove the consecutive pair $z,z+1$. The two residual blocks $[b,z-1]$ and $[z+2,c]$ are both even in length, start odd and end even. Their lengths grow with $E$. The selected $y_1$ lies centrally within the first residual block with both margins exceeding $2k$, by the chosen subintervals. Since $Q_k\nmid b$ and $Q_k\nmid y_1+1$, use the reflected directed-path lemma to traverse this residual block from $y_1$ to $z-1$. Then join $z-1$ to $z+2$ and traverse the second residual block increasingly to $c$. The joining labels differ by three and are both nonzero modulo three, since $z\equiv0\pmod3$; hence they are coprime. This constructs a path using exactly $M_1-2=L_1$ labels, including its root. Assign $z,z+1$ to the two bare clique vertices. All path and clique edges are coprime, and every label of $I$ has been used once. The graph and all its path lengths are exactly those of Case 1.

These two cases prove the construction for every sufficiently large even $N$. For the quantitative threshold, in the selection lemma all $r+1$ candidate subintervals have $\kappa=4^{-r}/24$. One may take $Y=\lceil\exp(C_1 n)\rceil$ with a sufficiently large absolute constant $C_1$, so that $C(r+2)^2\kappa^{-2}(\log Y)^4/Y<1/2$. The period bound $M_Y\le Y^Y$ shows that a threshold with $\log N\ge C_2Y\log Y$ suffices for the candidate counts and the prime-tail error; increasing the absolute $C_2$ also guarantees all the block-margin and primorial conditions above. This gives the stated doubly exponential threshold.

Finally, Theorem~\ref{thm:pendant-deficit} gives $\eta(K_n)\ge n-2$, since $\alpha(K_n)=1$. The construction achieves equality. Any connected graph of order $n$ is a spanning subgraph of $K_n$, so the identical path attachments give a uniformly prime graph by spanning-subgraph closure. Its added paths preserve the original cycles and increase each original degree by at most one. Thus $K_n$ attains the maximum of $\eta(G)$ and the maximum equals $n-2$.
\end{proof}

\begin{figure}[!htbp]
\centering
\begin{tikzpicture}[x=.90cm,y=.80cm,font=\small]
\node[anchor=west,font=\small\bfseries] at (0,3.12) {Exceptional odd start};
\draw[fill=CoverWash,draw=CoverTeal,thick] (0,1.5) rectangle (1.1,2.15);
\draw[draw=CoverInk] (1.1,1.5) rectangle (4.0,2.15);
\draw[draw=CoverInk] (4.0,1.5) rectangle (7.0,2.15);
\draw[draw=CoverInk] (7.0,1.5) rectangle (10.1,2.15);
\node at (.55,1.825) {$a,a+1$};
\node at (2.55,2.43) {$L_1$};\node at (5.5,2.43) {$L_2$};\node at (8.55,2.43) {$L_3$};
\foreach \x/\i in {2.55/1,5.5/2,8.55/3}{\fill[CoverTeal] (\x,1.825) circle (2.6pt);\node[below] at (\x,1.5) {$y_\i$};}
\node[anchor=west,font=\small\bfseries] at (0,.65) {Nonexceptional odd start};
\begin{scope}[yshift=-.50cm]
\draw[draw=CoverInk] (0,-.65) rectangle (4.0,0);
\draw[fill=CoverWash,draw=CoverTeal,thick] (2.7,-.65) rectangle (3.4,0);
\draw[draw=CoverInk] (4.0,-.65) rectangle (7.0,0);
\draw[draw=CoverInk] (7.0,-.65) rectangle (10.1,0);
\node at (2.0,.32) {$L_1+2$};\node at (5.5,.32) {$L_2$};\node at (8.55,.32) {$L_3$};
\node at (3.05,-.325) {$\bullet\ \bullet$};\node[below] at (3.05,-.65) {$z,z+1$};
\foreach \x/\i in {1.1/1,5.5/2,8.55/3}{\fill[CoverTeal] (\x,-.325) circle (2.6pt);\node[below] at (\x,-.65) {$y_\i$};}
\draw[CoverTeal,->,thick,bend left=40] (2.64,-.33) to (3.47,-.33);
\end{scope}
\end{tikzpicture}
\caption[Two arithmetic layouts for exact pendant augmentation]{Schematic for three pendant paths (not to scale). In the exceptional case the two bare clique labels occupy the initial pair. In the nonexceptional case they are selected from the interior of the special block; the jump across the removed pair connects its two residual segments. The lengths $L_i-1$ of the attached paths are identical in both cases. The reverse order of the blocks is also available in the second case.}
\label{fig:exact-pendant-layouts}
\end{figure}
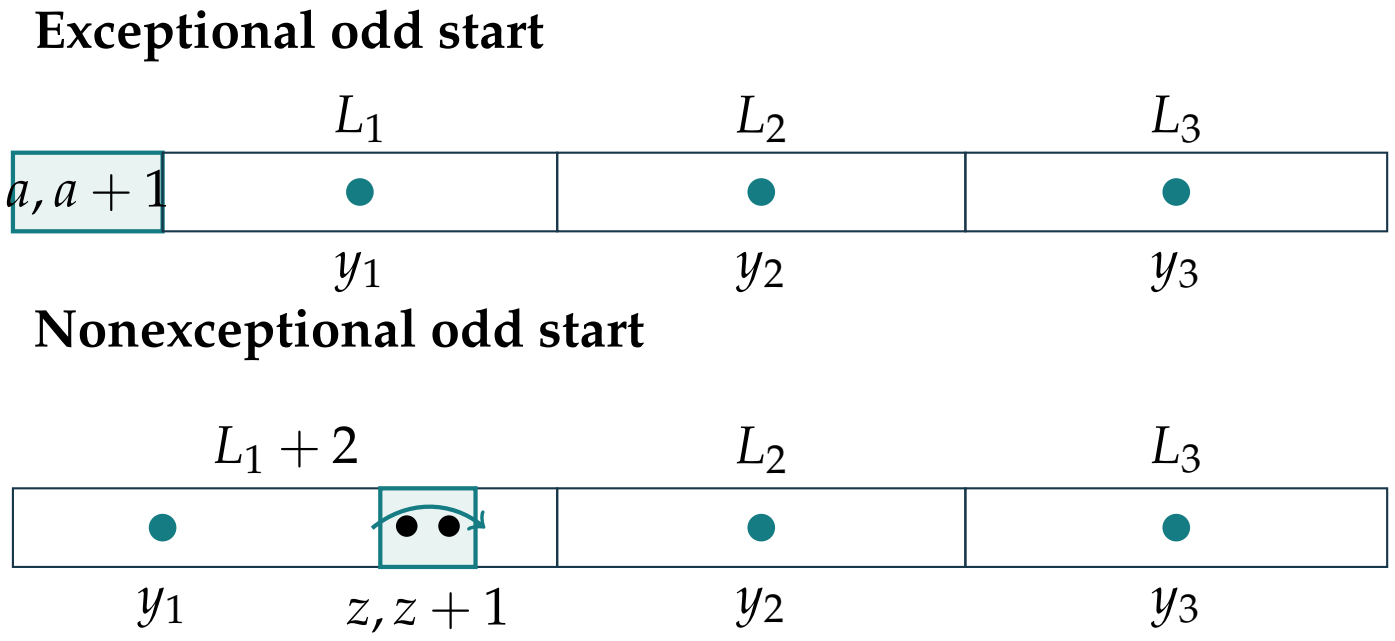

\begin{samepage}
The order parity in the theorem is necessary for a clique with exactly $n-2$ attached paths: Theorem~\ref{thm:pendant-deficit} forces all $n-2$ lengths to be odd and the augmented order to be even. Theorem~\ref{thm:exact-pendant} settles the exact path-count conjecture in every order $n$, and in fact achieves every sufficiently large permitted host order with distinct attachment roots. The earlier construction of Theorem~\ref{thm:universal-pendant}, which uses only one long path and single leaves, has a considerably smaller sufficient order threshold and remains relevant when minimizing the total number of added vertices. The sharp minimum host order under the exact $n-2$ path constraint is a distinct quantitative problem, addressed in Theorem~\ref{thm:exact-pendant-exponential}.
\end{samepage}

\section{Exact path counts and the exponential order barrier}\label{nav:sec:exact-path-counts}

The independence deficit gives the exact path count except for one additional obstruction, which is intrinsic to the maximum independent sets of the core.

\begin{theorem}[Exact pendant-path number from maximum independent sets]\label{thm:pendant-exact-deficit}
Let $G$ be connected, $n=|V(G)|$, $a=\alpha(G)$ and $d=n-2a$. Let $(\star)$ denote the property that some maximum independent set $I$ has an outside vertex $w$ with $|N_G(w)\cap I|=1$. If $G$ is uniformly prime, then $\eta(G)=0$. Otherwise,
\[
 \eta(G)=
 \begin{cases}
 1, & d\le0,\\
 d, & d>0\text{ and }(\star)\text{ holds},\\
 d+1, & d>0\text{ and }(\star)\text{ fails}.
 \end{cases}
\]
In every positive case, there are distinct attachment roots for which all independently sufficiently large odd path lengths work.
\end{theorem}
\begin{proof}
Suppose first $d>0$. Theorem~\ref{thm:pendant-deficit} gives $\eta(G)\ge d$. Equality requires all $d$ paths to be odd and the host order to be even. In a labeling of the host on an interval starting at the odd primorial $Q_N$, the even labels form an independent set of size $N/2$. The independence bound is tight, so exactly $a$ core vertices receive even labels and each odd external path has its unique maximum independent set on positions $1,3,\ldots$ (numbering outward from its root). The roots therefore lie outside the core maximum independent set $I$. Every odd-labeled external vertex has two even neighbors. Every attached root also has at least two even neighbors: one on its path and one in $I$ by maximality. But the label $Q_N$ has only one coprime even label in this interval, namely $Q_N+1$ (any other odd difference has an odd prime factor less than $N$). Consequently it must occur on an unattached core vertex $w\notin I$ with exactly one neighbor in $I$.

Conversely, given such $I,w$, choose $d$ distinct roots outside $I\cup\{w\}$, possible since $n-a-1\ge d$. In the graph $K$ with single-leaf stubs at these roots, $I$ together with all the stubs is independent of size $a+d=(n+d)/2$. Vertex $w$ has exactly one neighbor in that set. Theorem~\ref{thm:eventual-selected-attachments} supplies the desired extensions. If no such $I,w$ exists, take $d+1$ distinct roots outside any maximum $I$ (possible since $a\ge1$). The stub graph has odd order $n+d+1$ and an independent set of size $a+d+1=\lceil(n+d+1)/2\rceil$. The same theorem applies.

If $d\le0$ and $G$ is not uniformly prime, it has at least two vertices. Attach an odd stub to a vertex outside a maximum independent set. For even $n$ the stub graph has odd order and independence number at least $a+1\ge(n+2)/2$. For odd $n$ it has even order and $I$ contains an independent set of size $(n+1)/2$ omitting the stub. Both satisfy the selected-root criterion. One path is therefore sufficient and zero is not.
\end{proof}

\begin{corollary}[Complete multipartite pendant counts]\label{cor:multipartite-pendant-count}
For a connected complete multipartite graph of order $n$ with largest part $b\ge2$ and minimum degree at least two,
\[
 \eta(G)=\max\{1,n-2b+1\}.
\]
\end{corollary}
\begin{proof}
Every maximum independent set is a largest part, and every outside vertex has $b$ neighbors in it. A connected uniformly prime graph has minimum degree at most one, by the minimum-degree obstruction used in Theorem~\ref{thm:pendant-deficit}. Thus the minimum-degree assumption excludes uniform primality, and Theorem~\ref{thm:pendant-exact-deficit} gives the formula.
\end{proof}

For exact path counts at a complete core, the preceding doubly exponential sufficient threshold can be replaced by the correct exponential rate. We first need a selection estimate allowing blocks of very unequal lengths.

\begin{lemma}[Coprime selection in heterogeneous blocks]\label{lem:heterogeneous-pair-selection}
There are absolute constants $A,C>0$ with the following property. In an interval of $N$ positive integers let at most $n$ disjoint subintervals each have length at least $B\ge C(n+\log(2N))^A$. In one prescribed subinterval select consecutive labels $z,z+1$ with $z\equiv3\pmod6$; in every other subinterval select one label $y\equiv1\pmod6$. At most two starting positions in each subinterval may be forbidden arbitrarily. All selected labels can be made pairwise coprime.
\end{lemma}
\begin{proof}
Write $H=n+\log(2N)$ and $Y=H^6$. In a subinterval of length $\ell$, consider the appropriate progression of starting positions modulo six (both pair labels must lie in the subinterval). Its length is $m\asymp\ell$. Sieve out the primes $5\le p\le Y$ dividing the selected position or either member of its pair. For each such prime the number of excluded classes is one for a single and two for a pair. For squarefree $d$ supported on these primes, the count in the excluded CRT classes is $m\nu(d)/d+O(\nu(d))$, with $\nu(d)\le 2^{\omega_{\rm p}(d)}$. The local densities have sieve dimension at most two: their inverse products on a prime range are bounded by a constant times the square of the corresponding Mertens ratio, because the factors relative to $(1-1/p)^{-2}$ have convergent product. The dimension-two fundamental lemma of the combinatorial sieve (see Ford~\cite[Theorem~3.6]{FordSieve2023}) at level $D_0=\lfloor\sqrt m\rfloor$ gives at least $\gg m/(\log Y)^2$ admissible positions when $Y\le m^\delta$ for a sufficiently small absolute $\delta>0$. Indeed the relative main-term error can be made less than $1/2$ by taking $\log D_0/\log Y$ sufficiently large, and the summed remainder is $O(D_0\log D_0)=o(m/(\log Y)^2)$. Take $A$ sufficiently large and then $C$ sufficiently large. The bounded forbidden positions do not affect this lower bound. These estimates are uniform in the subinterval starts.

Choose independently and uniformly among the admissible positions in each subinterval. Between distinct selection units, small primes cannot cause conflicts: the stated residues handle two and three, and the sieve handles primes up to $Y$. The members of the pair are consecutive. Consider one endpoint in each of two distinct units of lengths $\ell_i\le\ell_j$. The probability that a particular prime $p>Y$ divides both is at most
\[
 C_0(\log Y)^4\frac{(\ell_i/p+1)(\ell_j/p+1)}{\ell_i\ell_j}.
\]
For $Y<p\le\ell_i$, its sum is $O((\log Y)^4/Y)$, by summing inverse squares. For $\ell_i<p\le\ell_j$, its sum is $O((\log Y)^4\log\log(3N)/\ell_i)$ by the prime reciprocal bound. For $p>\ell_j$ each possible endpoint range has at most one multiple. Such a prime must divide one of at most $\ell_i+\ell_j+O(1)$ nonzero differences between the two ranges; each difference is less than $N$ and has at most $\log N/\log\ell_j$ prime factors above $\ell_j$. Thus the last sum is $O((\log Y)^4\log N/B)$. A union bound over at most $(n+1)^2$ endpoint pairs is less than one for sufficiently large absolute $A,C$, since $Y=H^6$ and $B\ge CH^A$. Some choice has no conflict.
\end{proof}

\begin{theorem}[Sharp exponential rate at the exact clique path count]\label{thm:exact-pendant-exponential}
For $n\ge3$ let $P(n)$ be the least order of a uniformly prime graph formed from $K_n$ by adjoining exactly $n-2$ positive pendant paths at distinct roots. There exist absolute constants $A,C>0$ such that
\[
 \boxed{\quad 2^{n-2}+2\le P(n)\le C2^n n^A,\qquad
 \lim_{n\to\infty}\frac{\log P(n)}{n}=\log2.\quad}
\]
Moreover, for every even $N\ge C2^n n^A$ there is such a host of order $N$, with all attached paths odd.
\end{theorem}
\begin{proof}
For the lower bound set $r=n-2$. As in the proof of Theorem~\ref{thm:pendant-exact-deficit}, the host order $N$ is even, the paths are odd and the label $a=Q_N$ in the interval $[a,a+N-1]$ must occur at an unattached odd clique vertex. The unique even clique label must be $a+1$. Every one of the $r$ distinct attached roots has an odd label coprime to $a$, so its positive difference from $a$ must be a power $2^j$ with $j\ge1$ (an odd prime factor would divide $a$). The interval contains at least $r$ such powers, giving $N-1\ge2^r$. Since $N$ is even, $N\ge 2^r+2$. For $n=3$ the tadpole classification, Theorem~\ref{thm:tadpole-classification}, supplies every even order at least four.

Let $r\ge2$ and $N$ be even. Choose a power of two $u_r$ with $2u_r\le N<4u_r$, and put $u_i=u_r/2^{r-i}$ for $1\le i\le r$. For sufficiently large $N/2^n$, these are integral powers of two divisible by four. Set
\[
 B_0=2,\quad B_i=3u_i/2\ (1\le i<r),\quad B_r=N,
 \qquad L_i=B_i-B_{i-1}.
\]
The $L_i$ are positive even integers, have minimum $\gg N/2^n$, and $B_{i-1}\le u_i<B_i$. Also $L_r=N-3u_r/4>u_r$. The fixed host uses $r$ paths of lengths $L_i-1$ at distinct clique vertices and two bare vertices; its order is $2+\sum_i L_i=N$. Take an even $k\ge12$ with $k=O(\log N)$ and $Q_k>N$, possible by the prime number theorem. We initially impose $N/2^n\ge C_1(n+\log(2N))^A$ with sufficiently large absolute constants to ensure all margins and the hypothesis of Lemma~\ref{lem:heterogeneous-pair-selection}. By reflection (and, if necessary, positive translation by a multiple of the interval coprimality period) assume the interval starts at an odd integer $a$.

\emph{Case 1: $Q_{L_r}\mid a$.} Give the two bare vertices $a,a+1$ and the $r$ roots $a+u_i$. These clique labels are pairwise coprime. Indeed $a$ and the roots are odd and have dyadic differences from $a$; every odd prime factor of a difference between two roots or a root and $a+1$ is less than $u_r<L_r$, divides $a$, and cannot divide the root or $a+1$. The blocks $[a+B_{i-1},a+B_i-1]$ have even lengths $L_i$, contain the designated roots, and neither endpoint is divisible by $Q_k$ (only $a$ is, since $Q_k>N$ and $k\le\min_i L_i$). Neither endpoint is divisible by $Q_{L_i}$. Thus Theorem~\ref{thm:interval-hamiltonicity} gives a Hamiltonian cycle in each block; removing an edge incident with its root gives a path starting at that root. All lengths agree with the fixed host.

\emph{Case 2: $Q_{L_r}\nmid a$.} Use blocks of sizes $M_1=L_1+2$ and $M_i=L_i$ for $2\le i\le r$. They sum to $N$. In forward order the internal lower endpoints have offsets $B_i$ for $1\le i<r$; in reverse order they have offsets $N-B_i$. These sets are disjoint, since $B_i\le3u_r/4\le3N/8$. If $Q_k\nmid a$, at least one order avoids any exceptional lower endpoint because there is at most one multiple of $Q_k$ in the interval. If $Q_k\mid a$, use reverse order: only the first lower endpoint is exceptional, and its block has length $L_r$. Its lower endpoint is not divisible by $Q_{L_r}$ by the case assumption, and its upper endpoint is not divisible by $Q_k$ and hence not by $Q_{L_r}$. It has a Hamiltonian cycle by Theorem~\ref{thm:interval-hamiltonicity}.

Every block starts odd and ends even. For $i\ge2$ prescribe a root window of relative offsets between $M_i/3$ and $2M_i/3$. In the special block of length $M_1$ prescribe a root window between $M_1/4$ and $M_1/3$ and a bare-pair window between $2M_1/3$ and $3M_1/4$, rounding inward. Each window has length $\gg N/2^n$. Forbid root positions $y$ with $Q_k\mid y+1$ (at most one per window). Lemma~\ref{lem:heterogeneous-pair-selection} supplies the mutually coprime clique labels $y_i,z,z+1$ in these windows, the roots odd and $z\equiv3\pmod6$.

In each ordinary block, the reflected version of Lemma~\ref{lem:directed-central-path} applies from the central odd root to the upper endpoint, with margins at least $2k$; the lower endpoint and $y_i+1$ are nonexceptional. For the exceptional first block, when present, open its Hamiltonian cycle at the root instead. In the special block $[b,c]$, the lower endpoint is nonexceptional. After removal of $z,z+1$, apply the reflected directed lemma to $[b,z-1]$ from $y_1$ to $z-1$. Its margins are at least $2k$ by the windows. Join $z-1$ to $z+2$ (a coprime difference-three edge because $3\mid z$) and traverse the rest consecutively. This uses $L_1$ positions, starting at its root. The removed pair labels the two bare clique vertices. All blocks thus realize the same fixed host, independently of the starting integer.

Finally, the imposed inequality $N/2^n\ge C_1(n+\log(2N))^A$ holds for every $N\ge C_2 2^n n^A$ with a suitably enlarged absolute constant: at that threshold $n+\log(2N)=O_A(n+\log C_2)$, and $N/(n+\log(2N))^A$ increases once the denominator's logarithmic argument exceeds $A$. Increasing constants also absorbs rounding to an even order. This proves the upper bound and the limit.
\end{proof}

The preceding bound supplies every sufficiently large even order. To attain the minimum itself we must also accommodate very short paths. We place these paths together and move the entire group before choosing the roots of the long paths.

\section{The minimum order at the optimal clique path count}\label{sec:clique-min-order}

Write $r=n-2$ and take $r$ sufficiently large. Recall that $Q_m$ is the product of the odd primes less than $m$. Set
\[
 L_i=2^i\quad(1\le i\le r-1),\qquad L_r=2,\qquad
 L=2^{r-1},\qquad N=2L+2=2^r+2.
\]
A block of order $L_i$ will supply the root of path $i$ and its $L_i-1$ external vertices. The remaining two labels are for the bare core vertices. Thus the prescribed lengths are $2^i-1$ for $1\le i<r$ and one further length $1$.

Let $\delta$ be as in Lemma~\ref{lem:uniform-interval-sieve} and fix $B>6/\delta+10$. Define
\[
 t=\lceil B\log_2 r\rceil,\quad S=2^{t+1},\quad
 D=\prod_{i=1}^{t+1}(2^i-1),\quad Y=r^6,\quad K=L/S=2^{r-t-2}.
\]
For large $r$, $t<r-2$, $S\ge r^B$, and $K$ is an even integer. The short paths $1,\ldots,t,r$, together with the bare vertices, form a cluster occupying $S+2$ consecutive labels: $2+\sum_{i=1}^t2^i+2=S+2$. Choose an odd initial cluster label $b$ and an orientation $\sigma\in\{-1,1\}$. Give the bare vertices labels $b,b+\sigma$ and the short roots labels $b+\sigma2^i$ ($1\le i\le t+1$), the last root corresponding to path $r$. Each short path is labeled consecutively in the direction $\sigma$ starting at its root, and these segments and the bare pair partition the cluster. If $D\mid b$, the cluster clique labels are pairwise coprime: differences between two distinct roots, in absolute value, are $2^j-2^i=2^i(2^{j-i}-1)$ for $i<j$, and the differences from the even bare label $b+\sigma$ to the roots are $2^i-1$. Thus every relevant odd prime factor divides $D$ (differences from $b$ to the odd roots are dyadic), and the corresponding offsets $1,2,4,\ldots,2^{t+1}$ are not divisible by those odd primes.

The remaining large paths have indices $t<i<r$, in particular the largest one has length $L-1$ and root block length $L$.

\begin{lemma}[Selection relative to a movable cluster]\label{lem:clique-movable-selection}
Suppose a family of layouts partitions the $N$ labels into the short cluster and large path label sets. For a fixed $\sigma$, the odd cluster starts before imposing $D\mid b$ are
\[
 b=b_*+\sigma jS,\qquad j\in J,
\]
where $J$ is a consecutive interval of at least $K/2$ integers. Thus the cluster labels in each layout are as above. For every large path indexed by $i$ suppose a root window $W_i$ is a consecutive subinterval of its label set, of length between $c_0L_i$ and $L_i$ for a fixed absolute $c_0>0$. Allow at most two forbidden root positions in each window. Assume for an absolute $C_0$ that:
\begin{itemize}
\item any window label in $W_i$ is within $C_0L_i$ of every cluster clique label;
\item any two window labels in $W_i,W_j$ are within $C_0\max(L_i,L_j)$ of each other.
\end{itemize}
Then for sufficiently large $r$, some layout and one odd root in each large window, avoiding the forbidden positions, give pairwise coprime labels on all clique vertices.
\end{lemma}
\begin{proof}
Since $D$ is odd and $S$ is dyadic, the congruence $D\mid b$ selects one residue of $j$ modulo $D$. The number $R$ of allowed values satisfies
\[
 R\ge\left\lfloor K/(2D)\right\rfloor.
\]
Here $\log D\le (t+1)(t+2)\log 2/2$ and $t=O(\log r)$. Thus
$\log R\ge r\log 2-O((\log r)^2)$ for sufficiently large $r$, with an absolute implied constant. In the following estimates the only facts about this set needed are that it is an arithmetic progression of step $\sigma SD$ and that $R$ has this uniform exponential lower bound. The root windows themselves may depend on $b$; no progression-counting estimate is needed for their positions as $b$ varies.

Choose $b$ uniformly from these values. Let $\mathcal F(b)$ consist of primes $Y<p<N$ dividing at least one cluster clique label. Define
\[
 T(b)=\sum_{p\in\mathcal F(b)}p^{-1},\qquad
 V_i(b)=|\{p\in\mathcal F(b):p\le C_0L_i\}|.
\]
For $p>Y$ with $p\nmid D$, the probability that $p$ divides a specified cluster label is at most $p^{-1}+R^{-1}$, by progression counting. The number $\omega(D)$ of distinct prime divisors of $D$ is $O(t^2)$, and for these primes we can use the trivial probability bound one. There are $t+3$ cluster clique labels. The estimates $\sum_{j>Y}j^{-2}=O(1/Y)$, $\sum_{p<N}p^{-1}=O(\log r)$ by Mertens' prime-sum estimate, and $\pi(x)\le x$ therefore give
\[
 \mathbb E T\ll (t+t^2)/Y+t\log r/R,\qquad
 \mathbb E V_i\ll t\log r+t^2+tL_i/R .
\]
More explicitly, for primes not dividing $D$ the contribution to the reciprocal sum is at most $(t+3)\sum_{Y<p<N}(p^{-2}+1/(Rp))$, and to the count at most $(t+3)\sum_{Y<p\le\min(N-1,C_0L_i)}(p^{-1}+1/R)$. The primes dividing $D$ contribute at most $\omega(D)/Y$ and $\omega(D)$, respectively. All constants are uniform in the interval start (and may depend on the fixed $C_0$). Since $\sum_{t<i<r}1/L_i\le2/S$, Markov's inequality and the union bound give
\[
 \begin{aligned}&\Pr(T>r^{-2})+\sum_{t<i<r}\Pr(V_i>r^{-2}L_i)\\
 &\qquad\ll r^2((t+t^2)/Y+t\log r/R)
      +2r^2(t\log r+t^2)/S+r^3t/R=o(1).\end{aligned}
\]
For example, with $t=O(\log r)$, $Y=r^6$ and $S\ge r^B$, the terms not containing $R^{-1}$ are $O((r^{-4}+r^{2-B})(\log r)^2)$; the remaining terms tend to zero exponentially up to polynomial factors. Fix an allowed $b$ satisfying $T\le r^{-2}$ and $V_i\le r^{-2}L_i$ for all $i$. This fixes the layout and all root windows before the independent random choices below.

Lemma~\ref{lem:uniform-interval-sieve} with common difference one and Mertens' product estimate supply $\gg L_i/\log Y$ labels in $W_i$ avoiding all primes at most $Y$, since $|W_i|\ge c_0 L_i\ge c_0 S\ge c_0 r^B$ and $B>6/\delta+10$ ensures $Y\le |W_i|^\delta$. Here $c_0$ is fixed. In both applications we may take $c_0=1/4$ once $r$ is sufficiently large. All these sifted labels are odd. Remove the forbidden positions and all labels sharing a prime with a cluster clique label. Every possible common prime lies in $\mathcal F(b)$ and is at most $C_0L_i$ by the first distance bound. Thus at most $2+L_iT+V_i\le2+2r^{-2}L_i$ labels are removed. Each resulting set $A_i$ has size $\gg L_i/\log Y$.

Choose a label independently and uniformly from each $A_i$. For two large paths with $L_i\le L_j$, the probability of a common prime is at most
\[
 O\left((\log Y)^2
 \sum_{Y<p\le\min(N-1,C_0L_j)}
 (1/p+1/L_i)(1/p+1/L_j)\right)
 \ll(\log Y)^2(1/Y+(\log r)/L_i).
\]
Indeed each single divisibility probability follows by counting multiples in its window and dividing by $|A_i|$. In the expanded sum the mixed terms are bounded by the prime reciprocal sum $O(\log r)$, and the final term uses that the number of summands is at most $C_0L_j$. The distance bound rules out larger common primes. The union bound over the at most $r^2$ pairs is $O(r^2(\log Y)^2(1/Y+(\log r)/S))=O(r^{-4}(\log r)^2+r^{2-B}(\log r)^3)=o(1)$. The probability estimates concern the selected fixed layout and rely only on its distance and window-size bounds. Thus all large roots can be chosen mutually coprime and coprime to the cluster labels. This proves the lemma.
\end{proof}

\begin{theorem}[Exact minimum order at the optimal clique path count]\label{thm:clique-min-order}
For all sufficiently large $n$,
\[
 \boxed{P(n)=2^{n-2}+2.}
\]
With $r=n-2$, this minimum is attained by attaching paths of lengths $2^i-1$ for $1\le i<r$ and one additional path of length one at $r$ distinct vertices of $K_n$.
\end{theorem}
\begin{proof}
Theorem~\ref{thm:exact-pendant-exponential} gives the lower bound. For the converse use the block orders specified above. Their sum plus the two bare vertices is $2+(2^r-2)+2=2^r+2$. We use Theorem~\ref{thm:interval-hamiltonicity} for whole cycles and Lemma~\ref{lem:directed-central-path} for prescribed endpoints.

We may assume any given full interval $[a,a+N-1]$ starts odd; if it starts even, reflect the interval by $x\mapsto T-x$ for a sufficiently large positive even multiple $T$ of every prime less than $N$. The reflected positive interval starts odd and coprimality for distinct labels is preserved: if $p<N$ is prime then $p\mid T-x$ if and only if $p\mid x$, and primes $p\ge N$ cannot divide two distinct labels whose absolute difference is less than $N$.

Take an even $q\ge12$, $q=O(r)$, with $Q_q>\max(N,q^2)$, possible by the prime number theorem. For large $r$, $q<S<L$. There is at most one exceptional label $e$ divisible by $Q_q$ in the full interval.

\emph{Case 1.} $Q_L\nmid a$.

Allocate all paths contiguous blocks of orders $L_i$ except that the short paths and bare vertices occupy the cluster of length $S+2$. Choose whether the largest block (order $L$) is first or last. Among the intermediate large blocks of orders $S,2S,\ldots,L/2$, put an arbitrary subset before the cluster in decreasing order of sizes, and its complement after the cluster in increasing order. This gives cluster starts
\[
 b=a+jS\quad\text{if the largest block is last},\qquad
 b=a+L+jS\quad\text{if it is first},\qquad 0\le j<K,
\]
by binary expansion. The label intervals start odd; every large-block lower endpoint before the cluster is congruent to $a$ modulo $S$, and every one after it is congruent to $a+2$ modulo $S$.

We select the orientation so that no internal lower endpoint of a large block is exceptional. If $e$ is absent or even, take the largest last without restrictions; lower endpoints are odd. If $e$ is odd, put $h=e-a$ (even). Use the following rules:
\[
\begin{array}{c|c|c}
 h&\text{largest block}&\text{allowed }j\\ \hline
 0\le h<L&\text{first}&0\le j<K\\
 h=L&\text{last}&0\le j<K\\
 h=L+2&\text{first}&0\le j<K\\
 h>L+2&\text{last}&0\le j<K
\end{array}
\]
These exhaust the even offsets. In the first and last rows $e$ lies inside the largest block, strictly past its lower endpoint unless $h=0$. In the second row the cluster starts at offset $jS\le L-S$, so offset $L$ is either inside the cluster or after it. In the latter case all subsequent lower endpoints have residue $2$ modulo $S$, different from $h=L$. In the third row, if $j=0$ then offset $L+2$ belongs to the cluster; if $j\ge1$ then the cluster starts at offset at least $L+S>L+2$ and all earlier lower endpoints have residue $0$ modulo $S$, different from $h=L+2$. Thus the only possible exceptional lower endpoint of a large block is the global $a$, in the largest first block. In that circumstance the largest block has order $L$, $Q_L\nmid a$ by the case assumption, and its upper endpoint is not divisible by $Q_q$ and hence not by $Q_L$. Consequently it admits a Hamiltonian cycle.

For each large block take the central third as its root window and forbid the possible label $y$ with $Q_q\mid y+1$. The distance hypotheses of Lemma~\ref{lem:clique-movable-selection} hold, for example with $C_0=10$: on each side of the cluster a block of length $L_i$ has intervening blocks of strictly smaller dyadic lengths, whose sum is less than $L_i$. The cluster has length $S+2\le L_i+2$. Every point of that block is within $4L_i$ of every cluster point. The distance for the largest block itself is at most $N-1\le3L$; the triangle inequality through a cluster point bounds the distance between two large windows by $8\max(L_i,L_j)$. The central thirds have length at least a fixed positive multiple of $L_i$ for sufficiently large $r$, and both margins exceed $2q$. All $K$ values of $j$ are allowed in the chosen orientation. Lemma~\ref{lem:clique-movable-selection} supplies the clique labels. On every large block having nonexceptional lower endpoint apply the reflected form of Lemma~\ref{lem:directed-central-path} at its prescribed odd root. A Hamiltonian cycle in the full block need not exist, since its upper endpoint may be an exceptional even label; the directed-path lemma is designed to allow this. On the exceptional first block, if any, open the Hamiltonian cycle at its chosen root. All paths and the cluster now use the prescribed lengths and all the labels.

\emph{Case 2.} $Q_L\mid a$, and no exceptional Mersenne conflict.

Put bare labels $a,a+1$ and assign the roots $a+2^i$ for $1\le i\le r$. The paths of root block orders $2^i$ for $i<r$ use the consecutive labels from $a+2^i$ to $a+2^{i+1}-1$; the final block of order two begins at $a+2^r$. All labels are used. Differences between two odd roots have odd prime factors smaller than $L=2^{r-1}$, as do differences from $a+1$ to any root other than $a+2^r$. Hence those pairs are coprime. Differences from $a$ to any root are dyadic. For the last root and $a+1$ the difference is $p=2^r-1=2L-1$. If $p$ is composite its prime factors are at most $p/3<L$ and the pair is coprime. If $p$ is prime and $p\nmid a+1$, that pair is coprime as well. This proves the labeling except in the remaining case that $p$ is prime and $p\mid a+1$.

\emph{Case 3.} $Q_L\mid a$, $p=2L-1$ prime, and $p\mid a+1$.

In this case the consecutive dyadic blocks of Case 2 would fail at the last pair. Instead assign the largest path the nonconsecutive set of labels
\[
 [a,a+L-4]\ \cup\ [a+p,a+p+2].
\]
It has order $(L-3)+3=L$. Reserve its first two labels $a,a+1$ and last three labels $a+p,a+p+1,a+p+2$ for the end of its path. Its root window is the central third of $[a+2,a+L-4]$, an odd interval with both endpoints odd, of length $L-5$. This window has length a fixed positive multiple of $L$, and both margins are at least $2q$ for large $r$. The only exceptional label is $a$, since $Q_L\mid a$ and $q<L$. In this window $y-1$ is a label in the full interval different from $a$, so the directed-path condition $Q_q\nmid y-1$ is automatic.

The rest of the full labels form the interval $[a+L-3,a+2L-2]$ of order $L+2$, whose upper endpoint is odd. Traverse it in the decreasing direction, so that the short cluster and intermediate blocks (lengths $S,2S,\ldots,L/2$) are arranged before and after the cluster in the same decreasing/increasing order of sizes as in Case 1, now relative to that traversal direction. Every cluster start is odd and has the form
\[
 b=a+2L-2-jS,\qquad 0\le j<K.
\]
Use $\sigma=-1$ in Lemma~\ref{lem:clique-movable-selection}. All intermediate windows are central thirds, and the same distance bounds apply within this interval by reflection of the layout. The distance from the largest path's root window to any other window or cluster label is at most the full width $N-1\le3L$. Thus all distance hypotheses hold for $C_0=10$. All intermediate blocks have nonexceptional endpoints because $a$ is the only multiple of $Q_q$ in the full interval; each has order exceeding $q$, and therefore has a Hamiltonian cycle. Lemma~\ref{lem:clique-movable-selection} supplies all clique labels; open the cycle of each intermediate block at its chosen root, and label the short cluster consecutively in the decreasing direction.

For the largest path, apply Lemma~\ref{lem:directed-central-path} to $[a+2,a+L-4]$ at the selected odd root $y$ and endpoint $a+2$. Its upper endpoint is not exceptional. After reaching $a+2$, append the labels
\[
 a+1,\ a,\ a+p,\ a+p+1,\ a+p+2.
\]
All joining edges are consecutive except the edge from $a$ to $a+p$, which is coprime because $p$ is prime and $p\mid a+1$ implies $p\nmid a$. This path uses exactly the $L$ assigned labels, starting at the chosen clique root. It fills every reserved label and no label belonging to another block.

The three cases exhaust all odd starts. They use the same fixed graph and its prescribed path lengths; only the label allocations and path orderings vary by the interval. Reflection handles even starts. Hence the graph is uniformly prime of order $2^r+2$. All size conditions hold simultaneously beyond an absolute threshold, since $\delta,B$ and the window constants are fixed, $q=O(r)$, $S\ge r^B$ and $\log D=O((\log r)^2)$. None depends on the starting label.
\end{proof}

\section{The full order spectrum at the minimum path count}
\label{sec:clique-spectrum474}

\begin{theorem}[No gaps in the even clique spectrum]\label{thm:clique-spectrum474}
For all sufficiently large $n$, the orders of uniformly prime augmentations
of $K_n$ by exactly $n-2$ positive pendant paths at distinct vertices are precisely
\[
 \{2^{n-2}+2+2j:j=0,1,2,\ldots\}.
\]
For any fixed $A_0>0$, throughout this set up to order $2^{A_0 n}$
one may simply increase the longest path of
Theorem~\ref{thm:clique-min-order} by $2j$ edges, with the threshold
for $n$ allowed to depend on $A_0$.
\end{theorem}
\begin{proof}
The lower bound and parity follow from
Theorem~\ref{thm:exact-pendant-exponential} and its proof.
It suffices to establish the assertion about the longest path for
$A_0\ge2$, since the same earlier theorem covers every even order
above $2^{2n}$ for large $n$.

Retain $r,L,S,K,D,t,Y$ from the preceding section. Write
$M=L+2j$ and $N=M+L+2$. The largest block now has order $M$.
We can assume $M>L$ by Theorem~\ref{thm:clique-min-order}.
As there, reflect to an odd start $a$ and choose even $q\ge12$
with $Q_q>\max(N,q^2)$ and $q=O_{A_0}(r)$. Call multiples of $Q_q$
exceptional. There is at most one in the interval.

We use Lemma~\ref{lem:clique-movable-selection} with the original
window scales, including $L$ for the enlarged block. To justify this
extension, the short cluster, its progression and the bound
$R\ge\lfloor K/(2D)\rfloor$ on the number of admissible starts are unchanged.
The only estimates in that proof involving the full order are the
prime reciprocal sums up to $N$, still $O_{A_0}(\log r)$ since
$\log N=O_{A_0}(r)$. The counts of possible common primes are cut off
by distances between windows and cluster labels, independently of
the sizes of the unused portions of blocks. Thus the same probability
bounds tend to zero whenever the original distance and window bounds hold.

\emph{Nonprimorial start, $Q_L\nmid a$.}
Normally put the enlarged block first or last. In the remaining
segment of order $L+2$, use the binary layout of Case 1 of
Theorem~\ref{thm:clique-min-order}, with $K$ cluster starts.
If there is no odd exceptional label, put the enlarged block last.
Otherwise write the odd exceptional label as $a+h$.
For $h<M$ put the enlarged block first, and for $h>L+2$ one may
put it last. These choices place the exception within that block,
away from its lower endpoint except possibly at $h=0$.
In that event $Q_M\nmid a$ and the other endpoint is nonexceptional,
so Theorem~\ref{thm:interval-hamiltonicity} gives a Hamiltonian cycle.

The only uncovered possibility is $h=M=L+2$. Put the block of
order $L/2$ first, then the enlarged block, then the remaining
binary layout of order $L/2+2$. Measured from $a$, these three
segments occupy the respective offset intervals
\[
 [0,L/2-1],\qquad [L/2,L/2+M-1],\qquad [L/2+M,N-1].
\]
Since $L/2<h=M<L/2+M-1$, the exception lies strictly inside
the enlarged block. The smaller blocks have orders $S,2S,\ldots,L/4$,
so the cluster still has $K/2$ consecutive choices of index.

In the enlarged block take the middle third of its $L$ labels
nearest the cluster as the root window. In the special layout
$M=L+2$ use its last $L$ labels for this rule. Elsewhere use
central thirds. Within the binary layout the previous distance
bounds hold. The enlarged window is within $2L+2$ of the cluster,
and in the special layout the initial block of order $L/2$ is
within $2L+3$ of it. Thus $C_0=16$ suffices by the triangle inequality.
Exclude $y$ with $Q_q\mid y+1$ in each window. The selection lemma
now gives the clique. Open the cycle at its root if $h=0$,
and on each other large block use the reflected
Lemma~\ref{lem:directed-central-path} from the chosen odd root
to the upper endpoint. The lower endpoints are nonexceptional
and both margins exceed $2q$. Fill the cluster as before.

\emph{Primorial start, $Q_L\mid a$.}
First suppose the dyadic clique of Case 2 of
Theorem~\ref{thm:clique-min-order} is coprime.
Use its labeling through offset $L-1$ and keep the final two-label
block at offsets $2L,2L+1$. The enlarged path must start at $a+L$
and cover the offsets
\[
 [L,2L-1]\ \cup\ [2L+2,M+L+1].
\]
Choose a prime $L/3<\ell<2L/3$ not dividing $2L+2$.
The prime number theorem supplies many choices and at most one
such prime divides $2L+2$ for large $L$. Put $y=a+2L+2-\ell$.
The label $y$ is even. Its margins in $[a+L,a+2L-1]$ are
\[
 y-(a+L)=L+2-\ell,\qquad (a+2L-1)-y=\ell-3.
\]
Both exceed $L/3-3$, which exceeds $2q$ for large $r$.
Neither $y-1$ nor the upper endpoint is exceptional since $a$ is
the unique exceptional label. Reverse the path supplied by
Lemma~\ref{lem:directed-central-path} to go from $a+L$ to $y$.
Jump to $a+2L+2$ and continue consecutively to the end.
The jump is coprime since $\ell\mid a$ and $\ell\nmid 2L+2$.

Otherwise, by the difference calculation in Case 2, $p=2L-1$
is prime and $p\mid a+1$. Use Case 3 of the same theorem on
the first $2L+2$ labels. Its largest path ends with
$a+1,a,a+p,a+p+1,a+p+2$, the last label being $a+2L+1$.
Append all remaining labels consecutively to this path.
The clique is unchanged and exactly $M-L$ edges have been added.
This completes all cases.
\end{proof}

\chapter{Universal induced extensions}\label{nav:chap:induced-extension}

\section{Universal induced embeddings}\label{nav:sec:universal-embedding}\label{sec:universal-embedding}

\begin{definition}[Induced host and cycle-preserving extension]\label{def:induced-host}
A connected uniformly prime induced host of $G$ is a connected uniformly prime graph $H$ containing an induced copy of $G$. An extension is cycle-preserving if every cycle of the host is contained in the induced copy of $G$. In particular, adjoining trees at individual vertices of a connected $G$ introduces no new cycles. An induced host need not be cycle-preserving.
\end{definition}

The class of connected uniformly prime graphs is induced-subgraph universal. We prove a stronger assertion in which the order of the host can be prescribed beyond a threshold.

Lemma~\ref{lem:coprime-block-roots} supplies the pairwise coprime representatives used below.
Youssef and Almoreed~\cite[Theorem 1(ii)]{YoussefAlmoreed2020} prove induced universality for ordinary odd-prime graphs by placing the original vertices at pairwise coprime labels in an initial odd interval and filling the remaining labels with isolated vertices. The uniform result below instead supplies one fixed connected host of every sufficiently large prescribed order, valid on all ordinary translated intervals. Ordinary minimum coprime labelings and complete-core leaf coronas are studied in~\cite{AsplundFox2019,Lee2020Minimum}. Batta and Hajdu~\cite{BattaHajdu2026} give quantitative induced-representation bounds for common-factor graphs on initial integer intervals; our connected host must itself be uniformly prime, not merely representable in a fixed arithmetic host.

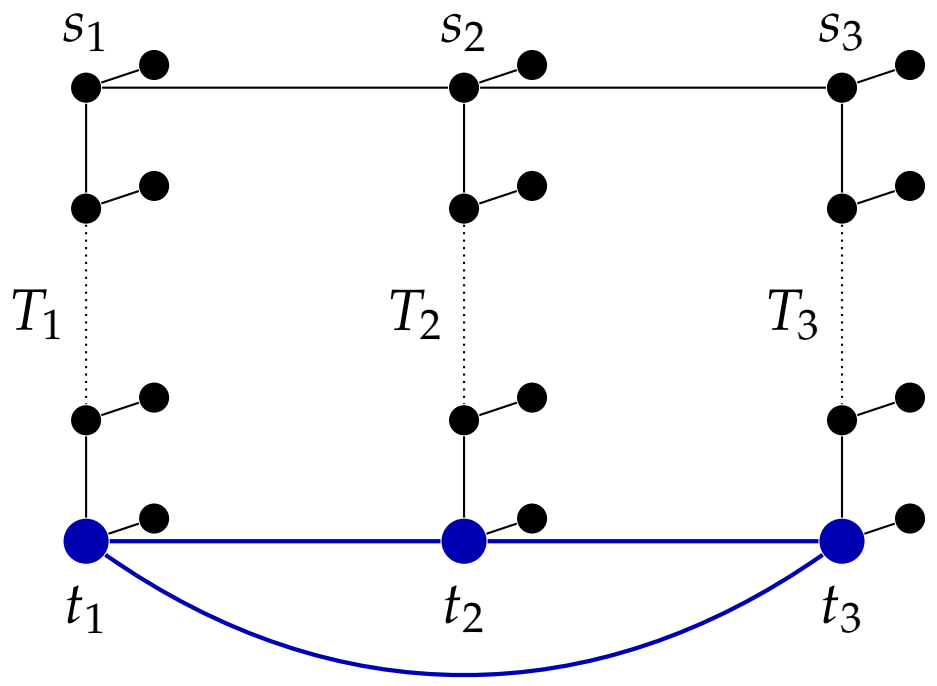
\begin{figure}[htbp]
\centering
\begin{tikzpicture}[x=1cm,y=1cm,vertex/.style={circle,fill=black,inner sep=2pt},root/.style={circle,fill=blue!70!black,inner sep=3pt}]
\foreach \i/\x in {1/0,2/2.5,3/5}{
 \node[vertex,label=above:$s_{\i}$] (s\i) at (\x,3) {};
 \node[vertex] (a\i) at (\x,2.2) {};
 \node[vertex] (b\i) at (\x,.8) {};
 \node[root,label=below:$t_{\i}$] (t\i) at (\x,0) {};
 \draw (s\i)--(a\i); \draw[densely dotted] (a\i)--(b\i); \draw (b\i)--(t\i);
 \foreach \v/\h in {s/3,a/2.2,b/.8,t/0}{\node[vertex] (leaf\v\i) at (\x+.45,\h+.15) {}; \draw (\v\i)--(leaf\v\i);}
 \node[left] at (\x,1.5) {$T_{\i}$};
}
\draw (s1)--(s2)--(s3);
\draw[blue!70!black,thick] (t1)--(t2)--(t3) (t1) to[bend right=35] (t3);
\end{tikzpicture}
\caption[Universal induced embedding by path coronas]{The universal induced embedding construction for $G=K_3$. Dotted segments represent omitted backbone vertices and their leaves. The three distinguished endpoints induce the blue triangle.}\label{fig:universal-induced}
\end{figure}

\begin{theorem}[Universal induced embedding]\label{thm:universal-induced}
For every finite simple graph $G$, there exists $N_0(G)$ such that for every $N\ge N_0(G)$ a connected uniformly prime graph $H$ of order $N$ contains $G$ as an induced subgraph. Moreover, $H$ can be chosen with $|E(H)|=N-1+|E(G)|$.
\end{theorem}
\begin{proof}
Write $V(G)=\{v_1,\ldots,v_n\}$ and first assume $n\ge2$. Choose a power of two $L\ge32n^3P^2$ with $P$ as in Lemma~\ref{lem:coprime-block-roots}, and set $q=L/2$. Take $n$ disjoint copies $T_i$ of the path $P_q$ with one leaf attached to each vertex. Denote their first and last backbone vertices by $s_i,t_i$. Add the edges $s_is_{i+1}$ for $1\le i<n$ and the edges $t_it_j$ precisely when $v_iv_j\in E(G)$ (Figure~\ref{fig:universal-induced}). The resulting graph $H_0$ is connected, has $nL$ vertices and $nL-1+|E(G)|$ edges, and its vertices $t_i$ induce $G$.

Partition any interval of $nL$ consecutive labels into blocks $I_i$ of length $L$. Write their odd labels as $b_i+2j$ for $0\le j<q$. Lemma~\ref{lem:coprime-block-roots} supplies pairwise coprime representatives $x_i=b_i+2k_i$ with $1\le k_i<q$. By Lemma~\ref{lem:flexible-endpoint}, the indices can be ordered from $0$ to $k_i$ with successive differences one or two. Assign the corresponding odd labels along the backbone of $T_i$, and assign each even label to the leaf of its odd partner in the partition of $I_i$ into consecutive pairs. All backbone edges have odd endpoints differing by two or four; all leaf edges have consecutive labels. The connecting edges $s_is_{i+1}$ have odd endpoints differing by the power of two $L$, and the edges $t_it_j$ have coprime endpoints by the choice of representatives. This proves uniform primality of $H_0$.

For $N=nL+r$, $r\ge0$, attach a pendant path of length $r$ to $s_1$. In an interval starting at $a$, label $H_0$ with the final $nL$ integers, starting at $b=a+r$. If $r>0$, label the added path from its attachment outward by $b-1,b-2,\ldots,a$. The label of $s_1$ is $b$ if $b$ is odd and $b+1$ otherwise. The joining edge therefore has consecutive labels or odd labels differing by two; all remaining new edges have consecutive labels. The induced copy of $G$ is unchanged and the edge count increases by $r$. For graphs of order zero or one, paths of any positive order suffice.
\end{proof}

\begin{corollary}
Connected uniformly prime graphs have unbounded clique number, chromatic number, treewidth, genus and maximum degree. Uniform primality is not hereditary under induced subgraphs, subgraphs, or minors, and cannot be characterized solely by forbidden induced subgraphs, subgraphs, or minors.
\end{corollary}
\begin{proof}
Apply Theorem~\ref{thm:universal-induced} to complete graphs of arbitrarily large order. The stated parameters are bounded below by the corresponding parameters of the embedded complete graph. The triangle is not uniformly prime, since $2$ and $4$ are not coprime, but it occurs as an induced subgraph of a connected uniformly prime graph. The closure properties necessary for the indicated forbidden-graph characterizations therefore fail.
\end{proof}

\begin{corollary}
For every nonnegative integer $k$, there exist connected uniformly prime graphs of every sufficiently large order with cyclomatic number exactly $k$.
\end{corollary}
\begin{proof}
Choose a finite simple graph with exactly $k$ edges and apply Theorem~\ref{thm:universal-induced}. The cyclomatic number of the connected host is $|E(H)|-|V(H)|+1=k$.
\end{proof}

\section{Induced extensions with a single leaf}\label{sec:one-leaf-induced}

The minimum-degree obstruction (Theorem~\ref{uni:thm:degree}) precludes induced universality within connected uniformly prime graphs without bridges. Nevertheless, the obstruction can be confined to just one edge at every sufficiently large even order. The following construction uses a path with overlapping cycles rather than pendant trees at the original vertices.

\begin{lemma}[A movable interior vertex on a cycle block]\label{lem:reversal-cycle-block}
Let $L\ge32$ be a power of two, and consider a path with positions $0,1,\ldots,L$, whose baseline labels are $c+\eta j$ at position $j$, where $c$ is odd, $\eta\in\{-1,1\}$, and all labels are positive. Add the edge joining positions $0$ and $L$. Put $m=L/2$, and choose an odd prime $L/8<p<L/4$ (Bertrand's postulate). There is an interval of $2p-1$ consecutive integers, centered at $c+\eta m$, such that all but at most two of its odd integers can be assigned to position $m$ in a coprime labeling of this cycle, leaving the labels at positions $0,1,2,L-2,L-1,L$ unchanged.
\end{lemma}
\begin{proof}
Reverse the length-$p$ segment starting at any position $s\in\{m-p+1,\ldots,m\}$. Its only changed path-edge pairs are at its two ends; their absolute differences are $p$, and they are coprime precisely when $p$ divides neither $c+\eta(s-1)$ nor $c+\eta s$. The endpoint chord still joins odd labels differing by $L$. Since $s$ ranges through $p$ consecutive integers, at most two choices are excluded. The label of position $m$ becomes $c+\eta(2s+p-1-m)$, ranging over all the odd integers of the stated interval. Every reversed segment is contained in positions $m-p+1,\ldots,m+p-1$, so all six required boundary labels remain fixed.
\end{proof}

\begin{theorem}[Single-leaf induced universality]\label{thm:one-leaf-induced}
Fix $0<\varepsilon<1$. Let $G$ be a finite simple graph of order $n\ge1$, maximum degree $\Delta$, and with an ordering of bandwidth at most $b$; put $D=1+\Delta$. There is a constant $C_\varepsilon$ such that, for every even integer
\[
 N\ge C_\varepsilon n\left(D^{2+\varepsilon}+D\log(b+2)\log(2+D\log(b+2))\right),
\]
there exists a connected uniformly prime graph $H$ of order $N$ containing $G$ as an induced subgraph, with
\[
 \Delta(H)\le\max\{4,\Delta+2\}.
\]
It has exactly one leaf; its $2$-core is $2$-connected and contains the induced copy of $G$. It has just one bridge, necessarily its pendant edge. In particular, at fixed maximum degree the sufficient order is $O_\Delta(n\log(2n)\log\log(4n))$, and at fixed maximum degree and bandwidth it is $O_{\Delta,b}(n)$.
\end{theorem}
\begin{proof}
Choose a power of two $L\ge32$ satisfying the bound of Theorem~\ref{thm:graph-block-selection} with a sufficiently large constant depending only on $\varepsilon$, so that $L$ is at most a constant times the expression in parentheses. It suffices to construct the host for every even $N\ge nL+2$.

Start with the path on positions $0,1,\ldots,N-1$. Partition its subpath from $1$ through $N-1$ into $n$ consecutive edge intervals (blocks) of length $L$, followed by blocks whose lengths are the distinct powers of two in the binary expansion of $N-2-nL$, in decreasing order. The residual length is even, so all these lengths are at least two and there is at most one block of length two, necessarily last. Adjacent blocks share just their boundary vertex. Add a chord from the first to the last vertex of every block. At every joint position $t$ between consecutive blocks, add the edge from $t-2$ to $t+2$. In the $i$th original length-$L$ block distinguish the vertex $w_i$ at its midpoint, and add exactly the edges $w_iw_j$ corresponding to edges of $G$ in the given ordering. These distinguished vertices are neither block endpoints nor bypass-edge endpoints. In particular, the added path and chords induce no edges among them, and each has degree $\deg_G(v_i)+2$.

The core obtained by deleting position $0$ is $2$-connected: each block is a cycle, and the bypass edge at each joint joins the two cycles on opposite sides of that joint away from it. Indeed, deleting a nonjoint vertex leaves all cycles connected through the unchanged joints; deleting a joint leaves its two incident cycles connected after deletion and joined by the bypass edge, with all other joints unchanged. These assertions also hold when the final block is a triangle. Each joint has two path edges and two block chords. It cannot be an endpoint of a bypass edge, since a block of length two can only be last, whereas all other blocks have length at least four. An internal block vertex has two path neighbors and at most two bypass edges (the first and last interior odd positions can coincide when the block length is four). The terminal vertex has one path edge, one block chord and at most one bypass edge. Position $1$ has at most three edges including the leaf edge. Thus the auxiliary degrees are at most four, position $0$ is the unique leaf, and its edge is the unique bridge.

Take any positive interval of length $N$. Since $N$ is even, one extreme is even. Assign the interval consecutively along the path starting with its even extreme at position $0$, in increasing or decreasing order as appropriate. Every block endpoint and bypass endpoint is odd, so all the added scaffold chords are coprime: their differences are powers of two. Choose the prime $p$ of Lemma~\ref{lem:reversal-cycle-block} once for $L$. For the $i$th length-$L$ block let $A_i$ be the set of odd labels attainable at $w_i$ under its local reversal, restricted to labels that are $y$-rough, where $y=L^{1/2-\sigma}$ and $\sigma>0$ is as in the proof of Theorem~\ref{thm:graph-block-selection}. By the reversal lemma, before deleting at most two labels this is the set of odd $y$-rough labels in an interval of length $2p-1\asymp L$. Lemma~\ref{lem:interval-linear-sieve} with margin $\sigma/2$ gives $|A_i|\gg L/\log L$ uniformly, since $y\le(2p-1)^{1/2-\sigma/2}$ for large $L$.

Choose independently and uniformly from the $A_i$. For an edge of $G$, the two label intervals are separated by at most $(b+1)L$ and each has length at most $L$. The proof of Theorem~\ref{thm:graph-block-selection} therefore applies with the same probability bound: primes $y<p'\le L$ contribute $O((\log L)^2/y)$, and primes $p'>L$ contribute $O(\log L\log((b+1)L)/L)$ since there are at most $2L-1$ possible absolute differences and at most one candidate multiple of each such prime per block. The dependency degree is at most $2\Delta-2$ when $G$ has an edge, so the same choice of $L$ (with its constant enlarged) permits the symmetric local lemma. If $G$ has no edges any choices suffice. Hence coprime representatives exist on all prescribed edges. Perform the corresponding reversals independently in the first $n$ blocks. Every boundary and bypass endpoint retains its label, the path and block chords are coprime by Lemma~\ref{lem:reversal-cycle-block}, and the edges of the prescribed induced subgraph are coprime by selection. This is a labeling of the same fixed graph for every interval of length $N$.

\end{proof}

When both extremes of a labeling interval are even, neither reflection nor a one-vertex extension at the leaf guarantees a coprime joining edge. The even-order result is already optimal in the number of bridges (and leaves), by Theorem~\ref{uni:thm:degree}.

\section{Arithmetic injection thresholds}\label{nav:sec:arithmetic-injection}
For a connected graph $G$, let $\operatorname{pr}(G)$ be its ordinary minimum coprime number, the least $N$ for an injective coprime labeling in $[1,N]$. Let $\rho_{\rm int}(G)$ be the least $N$ such that every positive interval of length $N$ supports a coprime injection of $G$, and write $h(G)=|V(G)|+\mu(G)$ for its minimum connected uniformly prime induced-host order.
\begin{proposition}\label{prop:arithmetic-host-threshold}
For every connected graph $G$,
\[
 \operatorname{pr}(G)\le\rho_{\rm int}(G)\le h(G).
\]
The minimum connected ordinary prime induced-host order equals $\operatorname{pr}(G)$.
\end{proposition}
\begin{proof}
The first inequality is specialization to start one and the second is restriction of a host labeling to the original vertices. Existence of the host follows from Theorem~\ref{thm:universal-induced}. For the final assertion take an ordinary minimum coprime labeling and replace any one label by 1 if 1 is unused. Attach one leaf at the vertex labeled 1 for each still unused label of the initial interval. This gives a connected prime induced host of order $\operatorname{pr}(G)$; the opposite inequality follows by restriction.
\end{proof}
\begin{proposition}[Finite clique and biclique injection thresholds]\label{prop:arithmetic-capacity}
The following entries give the indicated minimum injection lengths; a greater-than entry is a strict lower bound.
\begin{center}
\begin{tabular}{rrrrr}\toprule
$m$&$\operatorname{pr}(K_m)$&$\rho_{\rm int}(K_m)$&$\operatorname{pr}(K_{m,m})$&$\rho_{\rm int}(K_{m,m})$\\\midrule
2&2&2&4&5\\3&3&4&7&9\\4&5&6&9&12\\5&7&10&11&16\\6&11&14&15&$>17$\\7&13&$>17$&17&$>17$\\\bottomrule
\end{tabular}
\end{center}
\end{proposition}
\begin{proof}
The exact program \texttt{verify\_core\_capacity.cpp} constructs all ordered coprime hosts through interval length 17 by enumerating the full periods. For each subset $A$ of offsets, its common-neighbor mask is obtained by intersecting the neighbor masks of its members; this determines the largest possible opposite side for each size of $A$, with no overlap because the hosts have no loops. A subset is a clique precisely when the subset obtained by removing one vertex is a clique and all its vertices neighbor the removed vertex. Taking minima of these maximum capacities over all starts yields $\rho_{\rm int}$; taking start one yields the ordinary capacities. The possibilities are monotone in interval length by restricting to a shorter initial block, so the first attained length is the minimum. The ordinary balanced biclique values agree with the initial-interval computations of Berliner et al.~\cite{BerlinerEtAl2016}. The arithmetic thresholds need not equal fixed connected uniform host minima. For example, $K_6\circ K_1$ is ordinary prime, using core labels $(1,2,3,5,7,11)$ and respective leaf labels $(12,9,4,6,8,10)$, but it is not uniformly prime: $[24,35]$ contains no six pairwise coprime integers, since each integer has a divisor in $\{2,3,5,29,31\}$.
\end{proof}

\section{Cycle-preserving extensions of arbitrary graphs}\label{nav:sec:cycle-preserving}\label{sec:cycle-preserving}
We now show that the auxiliary edges joining the caterpillars in Theorem~\ref{thm:universal-induced} can be avoided when the prescribed graph is connected. Moreover, the degree increase at each original vertex can be reduced to one.

\begin{theorem}[Cycle-preserving extension]\label{thm:cycle-preserving}
Let $G$ be a connected graph of order $n\ge2$. For every sufficiently large $q$, attaching a copy of $(\mathcal C_q,z_{q-1})$ at each vertex of $G$ produces a uniformly prime graph $H$. Its order is $2qn$, its size is $(2q-1)n+|E(G)|$, and $\Delta(H)=\max\{3,\Delta(G)+2\}$. Every cycle of $H$ is a cycle of $G$. Moreover, such tree extensions exist at every sufficiently large order.
\end{theorem}
\begin{proof}
Partition the interval into $n$ blocks of length $2q$. Lemma~\ref{lem:restricted-roots}, with $r=1$ and $h=2$, supplies pairwise coprime odd representatives, each outside the first pair of its block. Apply Lemma~\ref{lem:flexible-endpoint} to the odd labels of each block, starting at its smallest odd label and ending at the representative. Label the leaves by the even partners in consecutive pairs. Backbone differences are two or four and leaf differences are one. The original edges of $G$ join pairwise coprime representatives. Thus the labeling is prime. The order, size and degree formulas follow from the construction. Each attached tree meets $G$ at only one vertex, so all its edges are bridges. To increase the order by any $d\ge0$, attach a path of length $d$ at the first backbone vertex of the first block. Label the original extension using the final $2qn$ integers, beginning at $b=a+d$, and the new path outward by $b-1,\ldots,a$. The joining edge has difference one or has odd endpoints differing by two, as in Theorem~\ref{thm:universal-induced}. This also preserves the cycles.
\end{proof}

\begin{lemma}[Degree-one odd root]\label{lem:odd-leaf-root}
In an interval of $2q$ integers with smallest odd integer $b$, let $y=b+2k\equiv7\pmod{30}$, where $1\le k\le q-3$. Then $\mathcal C_q$ admits a prime labeling with $w_{q-1}$ labeled $y$.
\end{lemma}
\begin{proof}
Use the permutation in Lemma~\ref{lem:flexible-endpoint} ending at $k$. Its last two indices are $k+2,k$. Label the backbone by the corresponding odd labels and the leaves by their even partners. Interchange the labels of $z_{q-1}$ and $w_{q-1}$. The pendant edge remains consecutive; the only other affected edge has labels $y+4$ and $y+\varepsilon$, where $\varepsilon\in\{-1,1\}$. Their difference is three or five. Since $y+4\equiv2\pmod3$ and $y+4\equiv1\pmod5$, the labels are coprime.
\end{proof}

\begin{theorem}[Degree-one extension]\label{thm:degree-one-extension}
For every connected graph $G$ of order $n\ge2$ and every sufficiently large $q$, attaching $(\mathcal C_q,w_{q-1})$ at every vertex produces a uniformly prime graph $H$ with $2qn$ vertices and $(2q-1)n+|E(G)|$ edges. In addition,
\[
\Delta(H)=\max\{3,\Delta(G)+1\}.
\]
Every original cycle is preserved and no new cycle is introduced.
\end{theorem}
\begin{proof}
Choose a reduced residue $r$ modulo $P$ in Lemma~\ref{lem:restricted-roots} by imposing $r\equiv7\pmod{30}$ and $r\equiv1\pmod p$ for all primes $7\le p\le32n^2$. The Chinese remainder theorem guarantees its existence. Apply that lemma with $h=4$ to blocks of length $2q$. The representatives satisfy the hypotheses of Lemma~\ref{lem:odd-leaf-root}. Label each rooted caterpillar accordingly. Original edges are coprime by the representative selection, and all remaining edges are coprime by the rooted lemma. Each original vertex acquires one neighbor, while the auxiliary vertices have maximum degree three for $q\ge3$. The cycle and counting assertions follow as before.
\end{proof}

\begin{figure}[htbp]
\centering
\begin{tikzpicture}[v/.style={circle,fill=black,inner sep=2pt},r/.style={circle,fill=blue!70!black,inner sep=3pt}]
\foreach \i/\x in {1/0,2/2.5,3/5}{
\node[r,label=below:$v_{\i}$] (r\i) at (\x,0) {};
\node[v] (a\i) at (\x,.65) {};
\node[v] (b\i) at (\x,1.4) {};
\node[v] (c\i) at (\x,2.7) {};
\node[v] (d\i) at (\x,3.4) {};
\draw (r\i)--(a\i)--(b\i); \draw[densely dotted] (b\i)--(c\i); \draw (c\i)--(d\i);
\foreach \p/\y in {b/1.4,c/2.7,d/3.4}{\node[v] (l\p\i) at (\x+.5,\y) {};\draw (\p\i)--(l\p\i);}
}
\draw[blue!70!black,thick] (r1)--(r2)--(r3) (r1) to[bend right=30] (r3);
\end{tikzpicture}
\caption[Cycle-preserving degree-one extension]{Degree-one rooted caterpillar extensions of a triangular core. Dotted segments suppress intermediate backbone vertices and their leaves. The original vertices gain exactly one neighbor.}\label{fig:degree-one-extension}
\end{figure}
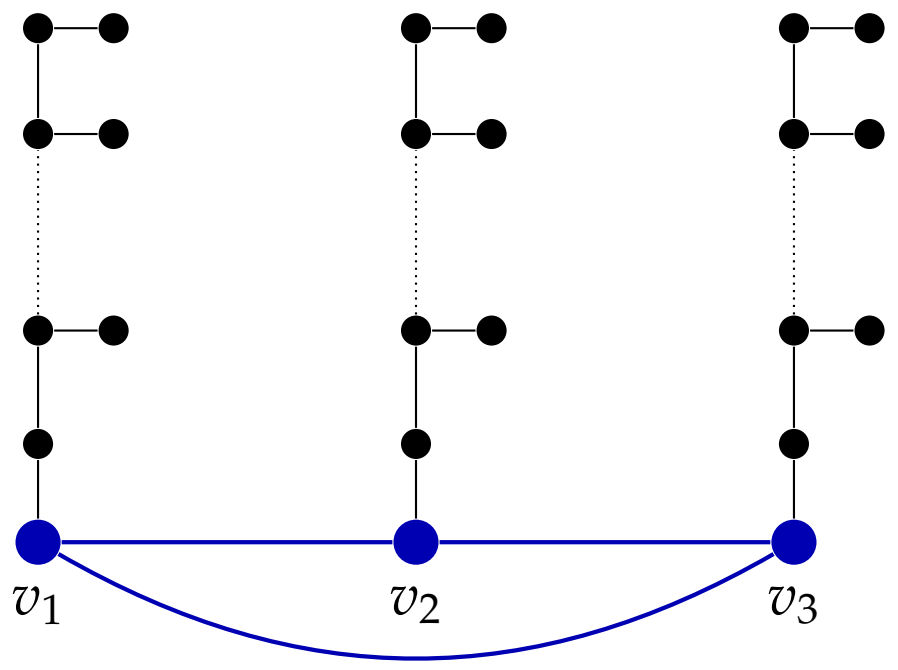

\begin{corollary}\label{cor:preserved-invariants}
For either construction above, and for any further pendant-path extension, the original graph is induced, its $2$-core is unchanged, and its cyclomatic number, chromatic number, clique number, treewidth and orientable genus are unchanged.
\end{corollary}
\begin{proof}
The added edges belong to trees attached at single vertices. Iterative deletion of leaves removes the added trees before computing the $2$-core. Each added vertex contributes one edge, preserving the cyclomatic number. Since $G$ is connected of order at least two, its chromatic and clique numbers are at least two and its treewidth is at least one. A coloring extends along each tree, and no clique of size greater than two uses a new vertex. A tree decomposition extends by adding bags consisting of the endpoints of each new edge, in attachment order. Conversely, restriction to $G$ gives the lower bounds. An embedding on a surface extends by drawing the trees in small neighborhoods of their attachment vertices, so the genus is unchanged as well.
\end{proof}

\section{Polynomial-order induced extensions}\label{nav:sec:polynomial-extension}
\label{sec:polynomial-extension}
The earlier universal embedding construction used a separate long block for every original vertex. We can substantially reduce the order by concentrating almost all prescribed vertex labels in a single interval block. The arithmetic ingredient is Theorem~\ref{thm:concentrated-coprime-roots}.

\begin{theorem}[One large rooted tree and polynomial host order]\label{thm:polynomial-extension}
There is an absolute constant $c>0$ such that for all sufficiently large $N$, every connected graph $G$ of order $n$ with
\[
 2\le n\le c\frac{\sqrt N}{\log N}
\]
has a connected uniformly prime extension $H$ of order $N$ with the following properties:
\begin{enumerate}
\item $G$ is induced in $H$, and all cycles of $H$ are cycles of $G$;
\item each original vertex acquires exactly one new neighbor, and all but one acquire just a single pendant leaf; the remaining vertex, which may be prescribed arbitrarily, supports one attached tree;
\item $|E(H)|=|E(G)|+N-n$ and $\Delta(H)=\max\{3,\Delta(G)+1\}$.
\end{enumerate}
\end{theorem}
\begin{proof}
First take $N$ even, choose a power of two $L$ with $N/4\le L\le N/2$, and put $q=L/2$ and $s=(N-L)/2-(n-1)$. For large $N$ the hypothesis gives $n=o(N)$, so $s\ge2$ and $q\ge3$. Fix any original vertex $v$ of $G$. As in Section~\ref{sec:cycle-preserving}, take the corona $\mathcal C_q=P_q\circ K_1$ of a path with backbone $z_0,\ldots,z_{q-1}$ and its corresponding leaves $w_0,\ldots,w_{q-1}$. Identify $v$ with $w_{q-1}$. At every other original vertex attach one pendant leaf. Take another path corona $\mathcal C_s$ with first backbone vertex $z'_0$, and add a single edge $z_0z'_0$. The resulting graph $H$ has order $L+2(n-1)+2s=N$. It is obtained by attaching trees, a single tree at each original vertex, so it is connected and its only cycles lie in $G$. The attachment at $v$ uses a leaf of $\mathcal C_q$ as its root; all other attachments are individual leaves. Thus the size and maximum degree assertions follow (the joining edge raises the degrees of the first backbone vertices from two to three).

Consider an arbitrary interval of $N$ consecutive positive integers, partitioned into a first block of length $L$ and a second block of length $N-L$. Theorem~\ref{thm:concentrated-coprime-roots}, with $\kappa=1/4$, $h=4$, $r_1=7$, $d_1=30$, $r_2=1$, $d_2=4$, supplies one root label $x\equiv7\pmod{30}$ in the first block and at least $n-1$ pairwise coprime root labels in the second block congruent to $1$ modulo four, all coprime to $x$, if $c$ is chosen sufficiently small. Each chosen label avoids its block's first and last four positions.

Partition each even-length block into consecutive pairs. In the first block write its odd labels as $b+2k$, $0\le k<q$. The selected label $x=b+2k$ has $1\le k\le q-3$, by the boundary exclusions. Apply Lemma~\ref{lem:odd-leaf-root} to label $\mathcal C_q$ with $w_{q-1}$ labeled $x$. The proof of that lemma, using the flexible-endpoint ordering, labels $z_0$ by $b$, the smallest odd integer of its block; the swap at the last backbone vertex does not affect $z_0$. This gives a coprime labeling of the first corona and sets the label of $v$.

Assign the $n-1$ chosen odd labels in the second block bijectively to the other original vertices, giving each attached leaf the even partner of its root in the consecutive-pair partition. All edges of $G$ have coprime endpoint labels by the choice of roots. Remove these $n-1$ pairs from the second block. No two removed pairs are adjacent, because all their odd members are congruent to $1$ modulo four; neither the first nor the last pair was removed. Label the backbone of $\mathcal C_s$ with the remaining odd labels in increasing order, giving each of its leaves the corresponding even partner. Successive backbone labels differ by two or four, so their odd endpoints are coprime. Every leaf edge is consecutive. In particular, the first and last backbone labels of $\mathcal C_s$ are the smallest and largest odd integers in the second block. The edge $z_0z'_0$ joins the smallest odd integers of the two blocks; these differ by exactly $L$, a power of two, and are therefore coprime. Every label is used exactly once, proving uniform primality.

If $N$ is odd, use the construction of order $N-1$, decreasing $c$ if necessary to ensure its numerical hypothesis. Add a pendant vertex to the last backbone vertex of $\mathcal C_s$. For every interval of length $N$, apply the even-order proof to its first $N-1$ labels and give the new vertex the final label. Its neighbor receives the largest odd integer among the first $N-1$ labels, so the joining labels are consecutive or are odd labels differing by two. The last backbone degree increases from two to three; the stated maximum degree and all other properties are preserved.
\end{proof}

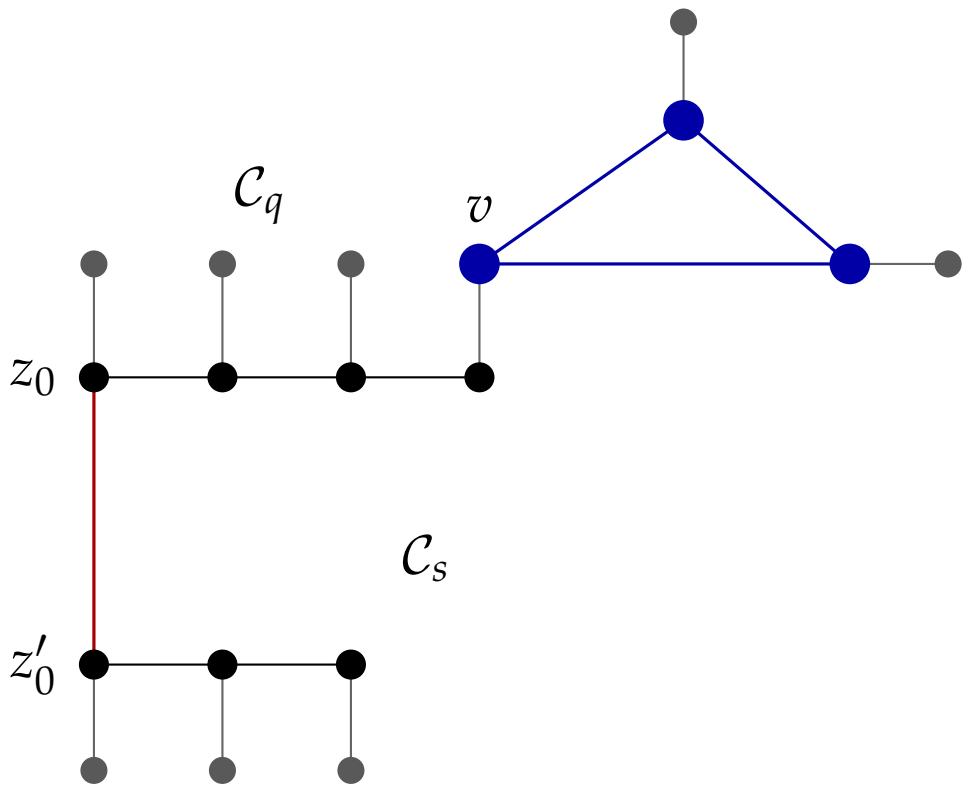
\begin{figure}[!htbp]
\centering
\begin{tikzpicture}[x=1cm,y=1cm,font=\small,dot/.style={circle,fill=black,inner sep=2pt},core/.style={circle,fill=blue!65!black,inner sep=2.7pt},leaf/.style={circle,fill=black!65,inner sep=1.8pt},term/.style={circle,fill=teal!70!black,inner sep=2.8pt},num/.style={circle,draw,fill=white,inner sep=1.5pt,minimum size=5.5mm},numblue/.style={num,draw=blue!70!black,fill=blue!9},numred/.style={num,draw=red!65!black,fill=red!8},boxnode/.style={rectangle,rounded corners=2pt,draw,fill=white,inner sep=3pt},blue/.style={blue!65!black,semithick},light/.style={black!60},red/.style={red!65!black,semithick}]
\coordinate (z0) at (0.000,1.300);
\coordinate (z1) at (0.850,1.300);
\coordinate (z2) at (1.700,1.300);
\coordinate (z3) at (2.550,1.300);
\coordinate (zl0) at (0.000,2.050);
\coordinate (zl1) at (0.850,2.050);
\coordinate (zl2) at (1.700,2.050);
\coordinate (zl3) at (2.550,2.050);
\coordinate (b) at (3.900,3.000);
\coordinate (leaf00) at (3.900,3.650);
\coordinate (c) at (5.000,2.050);
\coordinate (leaf10) at (5.650,2.050);
\coordinate (s0) at (0.000,-0.600);
\coordinate (s1) at (0.850,-0.600);
\coordinate (s2) at (1.700,-0.600);
\coordinate (sl0) at (0.000,-1.300);
\coordinate (sl1) at (0.850,-1.300);
\coordinate (sl2) at (1.700,-1.300);
\draw (z0)--(z1);
\draw (z1)--(z2);
\draw (z2)--(z3);
\draw[light] (z0)--(zl0);
\draw[light] (z1)--(zl1);
\draw[light] (z2)--(zl2);
\draw[light] (z3)--(zl3);
\draw[light] (b)--(leaf00);
\draw[light] (c)--(leaf10);
\draw[blue] (zl3)--(b);
\draw[blue] (zl3)--(c);
\draw[blue] (b)--(c);
\draw (s0)--(s1);
\draw (s1)--(s2);
\draw[light] (s0)--(sl0);
\draw[light] (s1)--(sl1);
\draw[light] (s2)--(sl2);
\draw[red] (z0)--(s0);
\node[dot] at (z0) {};
\node[left=3pt] at (z0) {$z_0$};
\node[dot] at (z1) {};
\node[dot] at (z2) {};
\node[dot] at (z3) {};
\node[leaf] at (zl0) {};
\node[leaf] at (zl1) {};
\node[leaf] at (zl2) {};
\node[core] at (zl3) {};
\node[above=4pt] at (zl3) {$v$};
\node[core] at (b) {};
\node[leaf] at (leaf00) {};
\node[core] at (c) {};
\node[leaf] at (leaf10) {};
\node[dot] at (s0) {};
\node[left=3pt] at (s0) {$z'_0$};
\node[dot] at (s1) {};
\node[dot] at (s2) {};
\node[leaf] at (sl0) {};
\node[leaf] at (sl1) {};
\node[leaf] at (sl2) {};
\node at (2.200,0.100) {$\mathcal C_s$};
\node at (1.100,2.500) {$\mathcal C_q$};
\end{tikzpicture}
\caption[Concentrated-root induced host]{The fixed induced host of Theorem~\ref{thm:polynomial-extension}: the blue triangle represents $G$, $v=w_{q-1}$ anchors the first corona, and the other core vertices have single leaves. The red edge is the only edge between the two coronas. Short coronas illustrate the structure, not the quantitative threshold.}
\label{fig:concentrated-root-host}
\end{figure}

\begin{corollary}[Near-quadratic universal augmentation bound]\label{cor:polynomial-mu}
There is an absolute constant $C>0$ such that every connected graph $G$ of order $n\ge2$ has a degree-one, cycle-preserving uniformly prime extension of every order $N\ge Cn^2(\log n)^2$, satisfying the structural conclusions of Theorem~\ref{thm:polynomial-extension}. In particular,
\[
 \mu(G)=O(n^2(\log n)^2)
\]
uniformly over connected graphs of order $n$. Every finite simple graph of order $n$, not necessarily connected, has a connected induced uniformly prime host of every order $N\ge C'(n+1)^2(\log(n+2))^2$, for an absolute constant $C'$.
\end{corollary}
\begin{proof}
The function $\sqrt N/\log N$ is increasing for $N>e^2$. At $N=Cn^2(\log n)^2$, its ratio to $n$ is
\[
 \frac{\sqrt C\log n}{\log C+2\log n+2\log\log n}.
\]
For $n\ge2$ this is at least $\sqrt C/(4+\log C/\log2)$, which tends to infinity as $C\to\infty$. Thus $C$ can be chosen uniformly so that the numerical hypothesis of Theorem~\ref{thm:polynomial-extension} holds at every order above the threshold, including its absolute lower threshold on $N$. For a disconnected graph first adjoin one new vertex adjacent to every original vertex to obtain a connected graph, and apply the connected result. The original vertices still induce the prescribed graph in the connected host. The trivial cases of graphs of order zero or one can be handled with paths.
\end{proof}

\begin{corollary}[Near-linear hosts for typical intervals]\label{cor:typical-extension}
There is an absolute constant $C$ such that every connected graph $G$ of order $n\ge2$ and every $N\ge Cn\log(2n)$ admit a fixed connected induced host $H$ of order $N$ with all the structural properties of Theorem~\ref{thm:polynomial-extension}, and with an $a$-prime labeling for a proportion $1-O(1/\log N)$ of starts modulo $\Pi_{<N}$. The exceptional fraction is bounded independently of $G$.
\end{corollary}
\begin{proof}
Use precisely the fixed two-block corona construction of Theorem~\ref{thm:polynomial-extension}. For even $N$ the two blocks have lengths comparable to $N$ and the boundary exclusions remove only eight positions from each. Apply Theorem~\ref{thm:typical-blocks} with classes $7\bmod30$ and $1\bmod4$ to the trimmed blocks. For all but $O(1/\log N)$ of starts, each block contains $\gg N/\log N$ mutually coprime representatives, coprime also across the blocks. By choosing $C$ large enough, $n-1$ representatives from the second block and one from the first suffice to carry out exactly the corona labeling proof. The inequality $n\le cN/\log N$ holds throughout the proposed range, by monotonicity and increasing $C$. For odd $N$, use the even-order padding of that theorem on the first $N-1$ labels. Each successful even-order labeling event produces a successful padded labeling. On a common multiple of the periods this gives at least the same success proportion; periodicity of the padded graph then gives that lower bound over $\Pi_{<N}$. The structural properties depend on the fixed host, not on the interval.
\end{proof}

For complete cores, the order $n\log n$ is necessary up to constants for any sequence of hosts that admits labelings on a proportion tending to one of starts: a labeling of a host containing $K_n$ requires $F_N(a)\ge n$, so Theorem~\ref{thm:average-coprime} implies $n=O(N/\log N)$. This typical-interval statement is distinct from the uniform augmentation problem.

\begin{corollary}[Quantitative complete-graph augmentation]\label{cor:clique-mu-polynomial}
As $n\to\infty$,
\[
 n(\log n)^2\frac{\log\log\log n}{\log\log n}\ll\mu(K_n)\ll n^2(\log n)^2.
\]
The lower bound also applies to the number of added vertices in any uniformly prime pendant-path augmentation of $K_n$, whenever such an augmentation exists.
\end{corollary}
\begin{proof}
The upper bound is Corollary~\ref{cor:polynomial-mu}. Any uniformly prime host containing $K_n$ has chromatic number at least $n$ and therefore order $N\gg n(\log n)^2\log\log\log n/\log\log n$ by Theorem~\ref{thm:asymptotic-clique-obstruction}. Subtracting the $n$ original vertices does not change the lower-bound order. The same reasoning applies to pendant-path hosts, which contain the original clique.
\end{proof}

\section{From interval injections to fixed hosts}\label{sec:fixed-host-transfer}

Write $H_c(n)=\min\{M:c(M)\ge n\}$, using Definition~\ref{def:minimax-coprime}. Thus $\rho_{\rm int}(K_n)=H_c(n)$. By Corollary~\ref{cor:uniform-clique-window}, $n\le H_c(n)\ll n^2\log^2(2n)$, as is seen by taking the interval length to be a sufficiently large constant times $n^2\log^2(2n)$. We write $W^{\rm conn}(N)$ and $W(N)$ for the largest clique numbers of connected and unrestricted uniformly prime graphs of order $N$.

\paragraph{Removing cycles outside a connected core.}
If $G$ is connected, the minimum $h(G)$ is unchanged by requiring a cycle-preserving extension. Indeed, contract the induced copy of $G$ in a connected host to a single vertex, discard loops and take a spanning tree of the resulting multigraph. Keep all edges of $G$ and only those remaining edges that lift the chosen tree. This spanning subgraph is connected and still induces $G$. Each retained edge outside $G$ is a bridge, since the cut of the corresponding tree edge lifts to a cut crossed only by this edge. Uniform primality passes to spanning subgraphs. The deletion is fixed independently of the label interval. Additional degree conditions on the original vertices will be checked separately.

\paragraph{Two short reservoirs.}\label{par:host-reservoir}
There is an absolute constant $C_0$ such that the following holds for sufficiently large $N$. Let $I$ be an interval of $N$ consecutive positive integers. Suppose two disjoint subintervals of $I$ each contain at least $C_0\frac{\log N}{\log\log N}$ consecutive odd labels. Even after excluding one endpoint from each odd progression, a coprime pair, one label from each progression, exists. For equal remaining lengths, independent uniform choices have probability less than $2/3$ of failing to be coprime.

\begin{proof}
After excluding the specified endpoints, truncate both odd progressions to the same number $T$ of terms, at least $C_0'\log N/\log\log N$ for a sufficiently large constant. Choose one label independently and uniformly from each. A common prime is odd and smaller than $N$. For primes $p\le T$ the failure probability is at most
\[
 \sum_{\substack{p\le T\\p\text{ odd}}}(1/p+1/T)^2
 \le \sum_{k=3}^{\infty}k^{-2}+O(\log T/T)
 \le 4/9+o(1).
\]
For $p>T$, at most one term of each progression is divisible by $p$, since their common difference is two. The differences between labels in the two progressions have at most $2T-1$ distinct values, all nonzero and smaller than $N$ in absolute value. Each such difference has at most $\log N/\log T$ distinct prime divisors exceeding $T$. Thus the total number of bad ordered pairs contributed by these primes is at most $(2T-1)\log N/\log T$. After division by $T^2$, their contribution to the failure probability is at most $2\log N/(T\log T)$. Since $T\log T$ is increasing for $T\ge2$ and $(C_0'\log N/\log\log N)\log(C_0'\log N/\log\log N)=(C_0'+o(1))\log N$, taking $C_0'$ sufficiently large makes the total failure probability less than $2/3$, uniformly for every permissible $T$. The same estimate holds without truncation for equal-size progressions. This proves the result upon increasing $C_0$ to absorb the endpoint exclusions.
\end{proof}

In the constructions below, the main block has length $D=dM+O(1)$ for a fixed $d\in\{2,3\}$ and the same parity as $N$. Take $N\ge dM+C\log(2M)/\log\log(3M)$ and divide the even surplus $t=N-D$ as equally as possible into two positive even reservoir lengths; each contains at least $t/4-1$ odd labels. For sufficiently large $M$, enlarging $C$ absorbs the bounded offset in $D$. If $t\le M$, then $N=O(M)$ and $\log N/\log\log N\ll \log(2M)/\log\log(3M)$. If $t>M$, then $N=O(t)$ and $\log N/\log\log N=o(t)$ as $t\to\infty$. Hence both reservoirs satisfy the preceding reservoir estimate uniformly over all orders above the threshold, including the loss of one excluded endpoint. For bounded $M$ there are only finitely many possible main-block lengths, and increasing the absolute constant ensures the same large-$t$ inequality.

We will reserve selected labels as core labels. Every remaining odd main label will be paired with a consecutive even label and used on a backbone path, its partner labeling a pendant leaf. Choose one contiguous run of reserved pairs (or reserved odd positions) as a split; further reserved positions may occur in either segment of the main block. Suppose both segments are nonempty, include the corresponding outermost odd label of the main block, and in increasing order within each segment all successive labels are coprime. There is then a coprime path on the remaining odd labels of both segments and both reservoirs, starting at the innermost remaining left odd and ending at the innermost remaining right odd. To construct it, traverse the left segment in decreasing order, enter the left reservoir at its largest odd, traverse that reservoir by Lemma~\ref{lem:flexible-endpoint} ending at a connecting label $z$ different from its largest odd, jump to a coprime label $w$ different from the smallest odd of the right reservoir supplied by the preceding reservoir estimate, traverse the latter in reverse flexible order ending at its smallest odd, and traverse the right segment in decreasing order. The two transitions between main block and reservoirs have odd label difference two. We may reverse the entire resulting path. In particular the graph of the backbone is independent of the locations of the reserved positions: only the length of the path matters.

\begin{theorem}[Transfer for connected cores]\label{thm:interval-fixed-transfer}
There is an absolute constant $C$ such that, for every connected graph $G$ with $M=\rho_{\rm int}(G)$ and every even integer
\[
 N\ge 3M+C\frac{\log(2M)}{\log\log(3M)},
\]
there is a connected uniformly prime induced extension of $G$ of order $N$. Each original vertex gains exactly one neighbor, no new cycle is created, and the only original vertex whose attached tree contains more than one new vertex can be prescribed arbitrarily. In particular,
\[
 \rho_{\rm int}(G)\le h(G)\le3\rho_{\rm int}(G)+O\left(\frac{\log(2\rho_{\rm int}(G))}{\log\log(3\rho_{\rm int}(G))}\right).
\]
\end{theorem}
\begin{proof}
Fix a core vertex $v_0$. Put $M=\rho_{\rm int}(G)$ and $n=|V(G)|$. Take the even main length $D=3M+8+\mathbf 1_{M\text{ odd}}$, let $b$ be its first label, and use the two reservoirs just described. Partition all three blocks separately into consecutive pairs. Choose the first term $u$ of the progression in $[b+4,b+6]$, with
\[
 u\equiv
 \begin{cases}
 1\pmod3,&b\text{ odd},\\
 2\pmod3,&b\text{ even}.
 \end{cases}
\]
The progression $u+3i$ for $0\le i<M$ lies in the main block, with at least two complete pairs at each boundary outside the progression.

By the Chinese remainder theorem choose a positive $B$ with
\[
 3B\equiv u\pmod p
 \quad\text{for every prime }p<N,\ p\ne3.
\]
An injection into $[B,B+M-1]$ by definition of $M$ gives core labels $u+3i_v$ in the main block, where $B+i_v$ is the label of $v$. If adjacent vertices shared a prime $p$ on transfer, then $p<N$ by distinctness and the interval length. The prime $3$ divides no term, and any other such $p$ would divide both auxiliary labels. This contradiction proves coprimality along core edges.

Reserve the pair containing each selected label. Consecutive possible progression terms have distance three, so no two of them lie in the same pair. Their pair indices have successive differences alternating between one and two. Hence a run of reserved pairs has length at most two. Between the odd labels of two successive unreserved pairs the difference is two, four or six. In the first two cases coprimality is automatic. In the last case the two intervening pairs are both reserved. If $b$ is odd, a double run necessarily consists of the pairs $[y,y+1]$ and $[y+2,y+3]$, with transferred core labels $y,y+3$ and $y$ odd, $y\equiv1\pmod3$. The neighboring unreserved odd labels are $y-2,y+4$, both congruent to two modulo three. If $b$ is even, a double run consists of $[y,y+1]$ and $[y+2,y+3]$, now with $y$ even, $y\equiv2\pmod3$, and the neighboring unreserved odds are $y-1,y+5$, both congruent to one modulo three. Thus the difference-six edges are also coprime.

Use the maximal reserved run containing the pair of the fixed vertex $v_0$ as the split in the preceding path construction. The two complete unused boundary pairs at each end ensure that both segments are nonempty and include the outermost odd labels of the main block. Assign the unused partner of every core label to its new leaf. Assign the remaining backbone odds in the constructed order and give every backbone vertex its even partner as leaf label.

It remains to attach the backbone to the new leaf of $v_0$. Let $x$ be the core label of $v_0$, $e$ its consecutive partner. If its reserved pair is isolated, and $x$ is even, then $e$ is odd and differs by two from either neighboring retained odd. If $x$ is odd, choose the side toward which its even partner faces; that partner differs by one from the neighboring retained odd. If the pair is in a double run and $x$ is even, it is an endpoint of the run and its odd partner differs by two from the retained odd on its outward side. If $x$ is odd, in the odd-start case it is the left-hand selected label $x\equiv1\pmod3$, and its even partner $x+1$ differs by three from the retained odd $x-2$. Neither is divisible by three. In the even-start case it is the right-hand selected label $x\equiv2\pmod3$, and its even partner $x-1$ differs by three from the retained odd $x+2$, again with neither divisible by three. In all cases the leaf label is coprime to the retained odd adjacent to one end of the split. Orient the backbone to begin at that end and join its first vertex to the leaf of $v_0$.

There are $N/2-n$ backbone vertices, each with a leaf. This number is positive because $n\le M$ and the reservoir lengths are positive. The original connected $G$, its $n$ new leaves, and this path with leaves joined by one edge to the specified leaf of $v_0$ describe a fixed graph for the given $G$, $v_0$ and $N$, not depending on $b$ or any labeling choice. The original graph is induced; the attached edges form trees, so no new cycle is created and each original vertex has precisely one new neighbor. All $N$ labels are used bijectively. Thus the host is uniformly prime. The bound on $N$ ensures the reservoirs, after increasing the absolute threshold constant. Taking the least permitted even order, which increases the threshold by less than two, proves the asserted upper bound, and restriction of a host labeling gives the lower bound.
\end{proof}

\begin{theorem}[Clique transfer]\label{thm:minimax-host-equivalence}
There is an absolute constant $C$ such that, for every $n\ge2$ and every integer
\[
 N\ge 2H_c(n)+C\frac{\log(2H_c(n))}{\log\log(3H_c(n))},
\]
there is a connected uniformly prime induced extension of $K_n$ of order $N$, with no new cycles. For even $N$ each original vertex gains exactly one neighbor. For odd $N$ the construction gives three new neighbors to one prescribed vertex and one to every other original vertex. Consequently
\[
 H_c(n)\le h(K_n)\le2H_c(n)+O\left(\frac{\log(2H_c(n))}{\log\log(3H_c(n))}\right).
\]
\end{theorem}
\begin{proof}
Write $M=H_c(n)$. Use the main length $D=2M+8+\mathbf 1_{N\text{ odd}}$ and two even reservoirs. Let $u$ be the third odd label of the main block; the $M$ odd labels $u+2i$ for $0\le i<M$ leave at least two unused odd positions at either boundary. Choose $B$ positive such that $2B\equiv u\pmod p$ for all odd primes $p<N$. In $[B,B+M-1]$, select $n$ pairwise coprime labels. Their transferred odd labels $u+2i$ are pairwise coprime, by the same prime-divisor argument.

At most one auxiliary label is even. Hence all but at most one selected index $i$ have the same parity. Consider the maximal consecutive run of selected odd positions containing the exceptional index, if one exists; otherwise choose any selected position. The run has length at most three, and every other selected position is isolated. Let $x$ denote the exceptional selected odd, or the chosen odd if there is no exception. Let $y_-$ and $y_+$ be the nearest unselected odd labels to the left and right of this run. Both differ from $x$ by two or four. Within each of the two segments on either side of this run, successive unselected odd labels differ by two or four.

If $N$ is even, partition the main block into consecutive pairs, and give each selected odd its even partner as a leaf label. Use the exceptional run as the split of the remaining odd progression. If the pairs have even-first order, assign the leftmost selected odd of the run to a fixed distinguished clique vertex; otherwise assign the rightmost selected odd to that vertex. Its even leaf label then differs by one from the retained odd on the outward side of the run. The clique can be labeled in this manner because its vertices are interchangeable. Complete the split backbone through the two reservoirs and orient it toward that adjoining leaf, exactly as in the even-order construction for Theorem~\ref{thm:interval-fixed-transfer}. This proves the degree-one conclusion for even orders.

If $N$ is odd, the main block has odd length. If it begins with an even label, remove the single label $e=x-1$ from its pairing. Otherwise remove the unselected odd label $e=y_+$. In both cases $e$ has the same parity as the first main label. The two main intervals on either side of $e$ have even lengths and can be partitioned separately into consecutive pairs. All selected odds remain, and each receives its even partner. For even $e$ the unselected odds are unchanged; for odd $e$ only the innermost remaining right odd was removed, and the two unused boundary positions guarantee that the right segment is still nonempty and includes the outermost main odd. The innermost remaining left odd is $y_-$. Every internal gap in either segment remains two or four. Use the two-reservoir path construction and assign $x$ to a fixed distinguished clique vertex. Join the first backbone vertex, labeled $y_-$, directly to this clique vertex, and place $e$ on one additional leaf at the same vertex. Both edges are coprime: $|x-y_-|\in\{2,4\}$, and either $e=x-1$ or $e=y_+$ with odd endpoints differing by two or four. Every backbone vertex again has its even partner as a leaf. This is a fixed host graph with $(N-1)/2-n$ backbone vertices and the indicated additional leaf.

The two parity constructions are allowed to use different graphs, but for each order the graph is independent of the interval start. They preserve all original cycles and introduce none. The announced bound follows from the reservoir lengths; restriction to the original clique proves the lower bound.
\end{proof}

For every $n$ we have
\[
 \max_{G\ {\rm connected},\ |V(G)|=n}\mu(G)=\mu(K_n).
\]
Indeed, take a minimum connected uniformly prime induced host of $K_n$ and delete the core edges absent from $G$. The resulting graph is uniformly prime by spanning-subgraph closure. Connectivity holds since every outside vertex retains a path to its first core vertex, and the new core is connected. The same deletion in a cycle-preserving host preserves that property.

For every fixed $C>2$ and sufficiently large $N$, taking $n=c(\lfloor N/C\rfloor)$ gives $H_c(n)\le\lfloor N/C\rfloor$, so Theorem~\ref{thm:minimax-host-equivalence} yields
\[
 c(\lfloor N/C\rfloor)\le W^{\rm conn}(N)\le W(N)\le c(N).
\]
The upper bound follows by restricting each labeling to a largest clique. We next improve the lower bound by using the arithmetic threshold at the next index.

\section{Near-optimal clique hosts}\label{sec:near-clique-hosts}

\begin{lemma}[Completing a block after reserving odd roots]\label{lem:bare-clique-block}
Let $[b,t]$ be an integer interval and let $S$ be a set of odd labels at distance at least twelve from both endpoints, with at most one member divisible by three. It is possible to give each $s\in S$ a distinct unused consecutive label, then order the remaining labels in a coprime path from $b$ to $t$.
\end{lemma}
\begin{proof}
Cover the integer line by overlapping blocks $[6j-3,6j+3]$, with successive blocks sharing only their common endpoint. First suppose $S$ contains no odd multiple of three. In each block the possible roots are $6j-1$ and $6j+1$. If exactly one is present, give the root the central even label $6j$ and retain the remaining labels in increasing order. The gap of three joins two integers not divisible by three. If both are present and $5\nmid 6j-2$, give them leaves $6j,6j+2$ respectively, retaining the path $6j-3,6j-2,6j+3$. Otherwise give them leaves $6j-2,6j$ respectively, retaining $6j-3,6j+2,6j+3$. In the latter case $5\nmid 6j-3$, so the step of five is coprime in either layout. Empty blocks require no modification.

If the unique odd multiple of three in $S$ is $f$, replace the two blocks meeting at $f$ by $[f-6,f+6]$. In this block write $l=f-6$, so $l\equiv3\pmod6$, and work in offsets from $l$. The possible root-offset set is $R=\{6\}\cup R'$ with $R'\subseteq\{2,4,8,10\}$. Table~\ref{tab:host-local-completion} gives a list of consecutive leaf offsets in increasing root order and a path on all remaining offsets, starting at $0$ and ending at $12$. The reflected patterns are obtained by replacing each offset $i$ by $12-i$ and reversing the path (the coprimality checks are the same with $l$ replaced by $-l-12$, which is still $3\bmod6$). The table lists the lexicographically smaller of each pair of reflected root sets.

\begin{table}[htbp]
\centering
\small
\setlength{\tabcolsep}{4pt}
\begin{tabular}{@{}llll@{}}
\hline
Roots & Leaf offsets & Path offsets & Excluded residue of $l$\\
\hline
$6$ & $5$ & $0,1,2,3,4,7,8,9,10,11,12$ & --\\
$2,6$ & $3,5$ & $0,1,4,7,8,9,10,11,12$ & --\\
$4,6$ & $3,7$ & $0,1,2,5,8,9,10,11,12$ & --\\
$2,4,6$ & $3,5,7$ & $0,1,10,9,8,11,12$ & --\\
$2,6,8$ & $3,5,9$ & $0,1,4,7,10,11,12$ & --\\
$4,6,8$ & $3,5,7$ & $0,1,2,9,10,11,12$ & $5\pmod7$\\
          & $5,7,9$ & $0,1,2,3,10,11,12$ & $4\pmod7$\\
$2,4,6,8$ & $3,5,7,9$ & $0,1,10,11,12$ & --\\
$2,6,10$ & $3,5,9$ & $0,1,4,7,8,11,12$ & --\\
$2,4,6,10$ & $1,3,5,9$ & $0,7,8,11,12$ & $0\pmod7$\\
            & $3,5,7,9$ & $0,1,8,11,12$ & $6\pmod7$\\
$2,4,6,8,10$ & $1,3,5,7,9$ & $0,11,12$ & $0\pmod{11}$\\
              & $3,5,7,9,11$ & $0,1,12$ & $10\pmod{11}$\\
\hline
\end{tabular}
\caption{Local completion when the middle odd label is reserved. A dash means no additional restriction.}
\label{tab:host-local-completion}
\end{table}

For verification, in each row the roots, their leaf offsets and the path partition $\{0,\ldots,12\}$, and every leaf has distance one from its root. The nonunit path jumps are only $3,7,9,11$. The endpoints of each jump of three or nine have offsets not divisible by three, and hence their labels are coprime. For a jump of seven or eleven the stated excluded residue is precisely the failure condition. Where two rows are given for a root set, the excluded residues differ modulo the same prime, so at least one row applies. Reflection is valid since $\gcd(l+12-i,l+12-j)=\gcd(-l-12+i,-l-12+j)$, using absolute values for negative inputs. This checks the entire table without a computational assumption. All blocks affected by $S$ are contained in $[b,t]$ by the boundary margins; their outer endpoints are retained. Concatenate the local paths at the common endpoints, listing all other labels consecutively. This gives the required path.
\end{proof}

\begin{theorem}[Near-optimal clique hosts]\label{thm:near-clique-host}
Put $M=H_c(n+1)$ and
\[
 E(M,n)=\frac{\log(2M)}{\log\log(3M)}+\frac{M}{n\log(2M)}.
\]
There is an absolute constant $C$ such that, for all sufficiently large $n$ and every integer $N\ge M+CE(M,n)$ there exists a connected uniformly prime induced extension of $K_n$ of order $N$, with no new cycles. In the range $N\le3M$ a prescribed clique vertex gains two neighbors and every other clique vertex gains one. In particular,
\[
 H_c(n)\le h(K_n)\le M+C' E(M,n),
 \qquad E(M,n)=O(\sqrt M),
\]
where $C'$ is absolute.
\end{theorem}
\begin{proof}
It suffices first to handle $N\le3M$. Choose an integer $T=\lceil C_2 E(M,n)\rceil$, with a sufficiently large absolute $C_2$. Take $C$ in the theorem sufficiently large that $D=N-4T\ge M+24$. We have $M\ge 2n$, since an interval of length $M$ can be chosen with only $\lfloor M/2\rfloor$ odd labels and a pairwise coprime set contains at most one even label. Consequently $D-2n\ge24$.

First construct an auxiliary host with a copy of $K_n$, one leaf at each core vertex, and a cycle formed by a bare arc of $D-2n$ vertices and a second arc of $2T$ vertices each carrying a leaf. Attach a fixed core vertex $v_0$ to the vertex $\zeta$ at position $T+1$ of the second arc, in the chosen cycle orientation. The graph has $2n+(D-2n)+4T=N$ vertices; it is connected, the clique is induced, and the only cycle not contained in the core is the indicated cycle.

Split any $N$-label interval into a left reservoir of $2T$ labels, a main block $[b,t]$ of $D$ labels, and a right reservoir of $2T$ labels. The interval $[b+12,b+M+11]$ contains $n+1$ mutually coprime labels. Discard its even label if there is one, and otherwise discard any one label. The remaining set $S$ consists of $n$ odd labels and has at most one multiple of three. Apply Lemma~\ref{lem:bare-clique-block} to pair each core label with its consecutive leaf and order the $D-2n$ residual labels on the bare arc from $b$ to $t$.

Pair the reservoir labels consecutively. In the right reservoir, traverse the odd labels from the smallest odd to a chosen different odd $w$, using Lemma~\ref{lem:flexible-endpoint}. Jump to an odd label $z$ in the left reservoir, different from its largest odd, and traverse the latter reservoir in reverse flexible order to its largest odd. Assign the even partners to the attached leaves. This labels the second arc, placing $z$ precisely at $\zeta$. Both junctions with the bare arc have difference one, or difference two with odd endpoints. We must choose $w,z$ with $\gcd(w,z)=1$ and an $s\in S$ with $\gcd(s,z)=1$, then assign $s$ to the fixed vertex $v_0$.

Choose $z,w$ independently uniformly among their $T-1$ possible odd labels, and $s$ independently uniformly from $S$. The equal-length reservoir estimate above gives $\Pr(\gcd(w,z)>1)<2/3$ for $C_2$ sufficiently large. Since any common prime of $s,z$ is odd and smaller than $N$, and every prime divides at most one element of $S$, the other failure probability is at most
\[
 \frac1n\sum_{\substack{3\le p<N\\p\ \mathrm{prime}}}\left(\frac1p+\frac1{T-1}\right)
 \ll\frac{\log\log(3N)}{n}+\frac{N}{nT\log(2N)},
\]
by Mertens' and Chebyshev's estimates. Since $M\ll n^2\log^2(2n)$ by Corollary~\ref{cor:uniform-clique-window}, the first term tends to zero uniformly for $N\le3M$ as $n\to\infty$. The second is arbitrarily small by increasing $C_2$, since $M\le N\le3M$. Choose $C_2$ so that the second term, including its implied constant, is less than $1/6$, and take $n$ large enough that the first term is less than $1/6$. The two failure probabilities then sum to less than one. All edges of the auxiliary host can now be labeled coprimely and all labels are used.

Delete the fixed cycle edge joining the last vertex of the bare arc to the first vertex of the second arc. This opens the cycle into a path without changing the attachment at $\zeta$. The host is still connected and retains every labeling just constructed. Its only cycles lie in the clique. The vertex $v_0$ has gained precisely its leaf and $\zeta$ as neighbors, while each other clique vertex has gained only its leaf.

For $N>3M$, Theorem~\ref{thm:minimax-host-equivalence} gives the required graph without any new cycle: its threshold is at most $2M+O(\log(2M)/\log\log(3M))<3M$ for large $M$. This also avoids any need to assume $N=O(M)$ in the probability estimates for arbitrarily large host orders. Finally, $M\ll n^2\log^2(2n)$ implies $M/(n\log(2M))\ll\sqrt M$, proving the error bound.
\end{proof}

\begin{corollary}[Asymptotic equality in natural density]\label{cor:near-clique-density}
For each fixed $\varepsilon>0$, all but $O_\varepsilon(\log(2x))$ integers $2\le n\le x$ satisfy
\[
 H_c(n)\le h(K_n)\le(1+\varepsilon)H_c(n).
\]
Thus $h(K_n)/H_c(n)$ tends to one in natural density. Moreover, for all sufficiently large $N$ and a sufficiently large absolute $C$,
\[
 c(\lfloor N-C\sqrt N\rfloor)-1\le W^{\rm conn}(N)\le c(N).
\]
\end{corollary}
\begin{proof}
Write $H_n=H_c(n)$. By monotonicity and the polynomial upper bound on $H_n$, the number of indices $2\le n\le x$ for which $H_{n+1}>(1+\varepsilon/2)H_n$ is at most $\log H_{\lfloor x\rfloor+1}/\log(1+\varepsilon/2)=O_\varepsilon(\log(2x))$. For all other sufficiently large $n$, the additive $O(\sqrt{H_{n+1}})$ term in Theorem~\ref{thm:near-clique-host} is absorbed by the remaining $\varepsilon H_n/2$. For the second assertion, put $m=\lfloor N-C\sqrt N\rfloor$ and $n=c(m)-1$. Then $H_c(n+1)\le m$ and $n\to\infty$ by Corollary~\ref{cor:uniform-clique-window}. The theorem applies at exact order $N$ on choosing $C$ sufficiently large. The upper bound is the restriction to clique labels.
\end{proof}

The density assertion does not require a pointwise estimate for $H_c(n+1)/H_c(n)$. The index shift in Theorem~\ref{thm:near-clique-host} allows the loss of one even label when selecting odd clique labels.

\begin{lemma}[Completion across short gaps]\label{lem:short-gap-completion}
Let $[b,t]$ be an integer interval of positive labels, and let $S$ be a subset of its odd labels, all at distance at least four from both endpoints. Suppose that $S$ contains no six consecutive terms of the odd progression. Then each label in $S$ can be assigned a distinct consecutive even partner, and the unused labels can be ordered on a coprime path from $b$ to $t$.
\end{lemma}
\begin{proof}
Keep all odd labels outside $S$. Between two consecutive retained odd labels $x<y$, write $y-x=2d$. All intermediate odd labels belong to $S$, so $1\le d\le6$. There is an even label $e\in\{x+1,y-1\}$ coprime to both $x$ and $y$. For $d=1$ this is immediate. Otherwise $2d-1\in\{3,5,7,9,11\}$ is a power of an odd prime $p$. If both candidates failed, the only possible shared prime of $x+1$ and $y$, and of $y-1$ and $x$, would be $p$. This would give $p\mid x,y$, contradicting $p\nmid 2d$.

Assign each reserved odd label to the left of $e$ its preceding even partner, and each reserved odd label to the right of $e$ its following even partner. This uses exactly the $d-1$ even labels between $x,y$ other than $e$, with no repetitions. The residual path through the gap is $x,e,y$. Do this independently for all gaps, concatenating at the retained odd labels. If either interval endpoint is even, include it next to the consecutive retained boundary odd. The margin assumption makes the first and last odd labels retained. The resulting path uses exactly the labels outside the reserved odd labels and their partners, and has the specified endpoints.
\end{proof}

\begin{lemma}[Completion across an isolated seven-root run]\label{lem:isolated-seven-gap}
Let $[b,t]$ be an interval of positive integers and $S$ a set of odd labels at distance at least four from both endpoints. Suppose that no run of consecutive odd labels in $S$ has length greater than nine, and that at most one run has length seven. If such a run exists, assume that each of its two neighboring runs, if separated from it by just one retained odd label, has length at most three, and that at most one of these neighboring runs has length greater than one. Then every root in $S$ has a distinct consecutive even partner and the residual labels admit a coprime path from $b$ to $t$.
\end{lemma}
\begin{proof}
For consecutive retained odds $x<y$, write $y-x=2d$. As in Lemma~\ref{lem:short-gap-completion}, the two candidate spare even labels are $x+1,y-1$. Except for $d=8$, every $d$ in $2\le d\le10$ has $2d-1$ an odd prime power. Hence one candidate is coprime to both retained odds; $d=1$ is immediate. Pair the reserved odds before this spare even with their preceding even labels, and those after it with their following even labels, and traverse the gap through the spare even.

For $d=8$, write $y=x+16$. Even if neither extreme candidate succeeds, an interior spare even might succeed. In fact the exact obstruction to a spare even coprime to both $x$ and $y$ is
\[
 x\equiv12815\quad\hbox{or}\quad2184\pmod{15015}.
\]
To prove this, failure for the offsets $1,15$ requires that $x$ and $y$ both have a prime divisor in $\{3,5\}$. They cannot share either prime, since their difference is sixteen. By signed reflection $x\mapsto -x-16$, it suffices to assume $3\mid x$ and $5\mid y$. Failure for the offsets $5,7,13$ then forces $11\mid y$, $7\mid x$ and $13\mid x$, respectively. Conversely, these five divisibilities block all eight odd offsets $1,3,\ldots,15$: they are blocked, in order, by primes $5,3,11,7,3,5,13,3$. The congruences give $x\equiv12815\pmod{15015}$ by the Chinese remainder theorem, with its reflected class $2184$. This proves the obstruction.

It remains to repair a gap in one of these two classes. Let $x-2l$ and $y+2r$ be the retained odds immediately outside the pair $x,y$. They exist by the boundary margin. The hypotheses give $1\le l,r\le4$, with $\min(l,r)\le2$. Work in offsets from $x$. In each of the three gaps between $-2l,0,16,16+2r$, leave exactly one even label unassigned and pair the reserved odd labels with their consecutive even partners as above. Table~\ref{tab:seven-gap-repair} gives the order of the four retained odds and three spare evens. The two rows for each profile are written as two columns: the first requires $x\not\equiv0\pmod{17}$, the second $x\not\equiv1\pmod{17}$. The table is for the class $x\equiv12815\pmod{15015}$; for the other class reflect all offsets $i\mapsto16-i$, interchange $l,r$ and reverse the path, applying the first-class test to $-x-16$.

\begin{table}[htbp]
\centering
\small
\setlength{\tabcolsep}{4pt}
\begin{tabular}{@{}rrll@{}}
\toprule
$l$ & $r$ & $x\not\equiv0\pmod{17}$ & $x\not\equiv1\pmod{17}$\\
\midrule
1&1&$-2,-1,0,17,16,15,18$&$-2,9,0,-1,16,17,18$\\
1&2&$-2,-1,0,17,16,11,20$&$-2,9,0,-1,16,17,20$\\
1&3&$-2,-1,0,17,16,15,22$&$-2,11,16,-1,0,21,22$\\
1&4&$-2,-1,0,17,16,15,24$&$-2,-1,16,21,0,13,24$\\
2&1&$-4,-1,0,17,16,15,18$&$-4,17,16,-1,0,13,18$\\
2&2&$-4,-1,0,17,16,11,20$&$-4,17,16,-1,0,13,20$\\
2&3&$-4,-1,0,17,16,15,22$&$-4,21,0,-1,16,15,22$\\
2&4&$-4,-1,0,17,16,15,24$&$-4,21,0,-1,16,15,24$\\
3&1&$-6,-1,0,17,16,15,18$&$-6,9,0,-1,16,17,18$\\
3&2&$-6,15,16,17,0,-1,20$&$-6,9,0,-1,16,17,20$\\
4&1&$-8,-1,0,17,16,15,18$&$-8,17,16,-1,0,13,18$\\
4&2&$-8,-1,0,17,16,11,20$&$-8,17,16,-1,0,13,20$\\
\bottomrule
\end{tabular}
\caption{Repair of the isolated seven-root run in the first obstructed residue class.}
\label{tab:seven-gap-repair}
\end{table}

Every displayed path contains exactly one interior even offset from each of the three gaps, and starts and finishes at the prescribed retained odds. For an edge of difference $17$, the first column excludes precisely the residue $0$, and the second excludes precisely the residue $1$. All other edge differences have prime support in $\{3,5,7,11,13\}$ or are one. Their coprimality follows by checking that $12815+i$ is nonzero modulo each odd prime dividing $|i-j|$, for the corresponding offsets $i,j$. Thus the two columns cover every residue modulo seventeen; the remaining labels are assigned by the consecutive pairings, so no other congruences are required. The reflected construction has the same checks, since negating both labels preserves coprimality.

Replace the three gaps by this one repaired path when necessary, and complete all other gaps individually. No second exceptional run exists. Concatenating at the retained odd endpoints, and appending the first or last interval label when even, yields the required path covering all and only the residual labels.
\end{proof}

The obstruction in the proof is sharp for completing a single gap without using either neighboring gap: for $x\equiv12815$ or $2184\pmod{15015}$, the seven selected odds force seven of the eight interior evens to be used as partners, and the one remaining even cannot join both retained endpoints. The repair exchanges the order of residual labels or their choice of partner across adjacent gaps rather than changing the core injection.

\begin{proposition}[Completion for independence number at most four]\label{prop:four-alpha-completion}
Let $G$ be a nonempty graph with $\alpha(G)\le4$ and $M=\rho_{\rm int}(G)$. Every positive interval of length at least $2M+8$ has a coprime injection of $G$ into its interior odd labels, together with a distinct consecutive even partner for each core label and a coprime path on all the residual labels between the interval's two extreme labels.
\end{proposition}
\begin{proof}
In the interior interval of length $2M$ starting four positions above the lower endpoint, let $u,u+2,\ldots,u+2(M-1)$ be the full odd progression. Choose a positive $B$ by the Chinese remainder theorem with $2B\equiv u\pmod p$ for every odd prime $p<2M$. A coprime injection into $[B,B+M-1]$ transfers to a coprime injection on the progression: a common prime on a transferred edge would be odd and divide the difference of the auxiliary indices, and hence would have divided both auxiliary labels.

The selected even auxiliary labels form an independent set, so there are at most four. Thus the selected indices have no run of length ten, and at most one run of length seven. If a seven-run occurs, it consumes at least three of the four even auxiliary labels. Every other run then has length at most three, and at most one of the other runs has length greater than one: any run of length at least two contains an even auxiliary label. These facts in particular give the hypotheses of Lemma~\ref{lem:isolated-seven-gap} for the neighboring runs of a seven-run. The four-position margins are sufficient at both ends of the original interval, so the lemma gives the pairings and path.
\end{proof}

\begin{lemma}[Completion with a bounded run budget]\label{lem:ten-alpha-gap-completion}
Let $[b,t]$ be an interval of positive integers and let $S$ be a set of odd labels at distance at least four from both endpoints. Write $r_1,\ldots,r_k$ for the lengths of the maximal runs of consecutive odd labels in $S$. If
\[
 \sum_{j=1}^k\lfloor r_j/2\rfloor\le10,
\]
then every label in $S$ can be assigned a distinct even partner coprime to it, and all remaining labels can be ordered on a coprime path from $b$ to $t$.
\end{lemma}
\begin{proof}
If $S$ is empty, use the consecutive interval order. Otherwise keep the odd labels outside $S$. Between consecutive retained odds $x<y$, write $y=x+2d$. The $d-1$ interior odds are reserved. First try to leave one spare even $x+j$ with $1\le j<2d$, $j$ odd, which is coprime to both $x$ and $y$. If this is possible, use the residual path $x,x+j,y$ and assign each reserved odd before $x+j$ its preceding even partner and each reserved odd after it its following even partner. This pairs all but the spare even. The run budget implies $d\le22$ for every gap.

\emph{Obstruction classes.} Failure for a particular $j$ is equivalent to at least one of the congruences
\begin{equation}\label{eq:ten-alpha-failure-clause}
 x\equiv0\pmod p\quad(p\mid j),\qquad
 x\equiv-2d\pmod p\quad(p\mid 2d-j)
\end{equation}
holding, where $p$ is prime. Thus failure for all $j$ is a finite conjunction of disjunctions of prime-residue conditions. For $1\le d\le22$, the exact solutions occur at $d=8,11,17,18$ only. The following table gives the residue vectors, together with their images under the signed reflection $x\mapsto-x-2d$. All prime entries in a row are required simultaneously.
\[
\begin{array}{c|rrrrrrrrrr}
 d &3&5&7&11&13&17&19&23&29&31\\\hline
 8 &0&4&0&6&0&-&-&-&-&-\\
 11&0&3&6&0&0&12&0&-&-&-\\
 17&0&0&0&10&0&0&0&12&0&0\\
 18&0&0&6&0&a&b'&c'&e&22&0
\end{array}
\]
In the last row $(a,e)\in\{(0,0),(3,10)\}$ and independently $(b',c')\in\{(0,0),(15,2)\}$. Dashes impose no restriction. These 14 classes (including the reflections) can be verified by direct branching on~\eqref{eq:ten-alpha-failure-clause}: start with no residues fixed; choose an unsatisfied clause and branch on its possible prime-residue entries, discarding conflicts with previously fixed entries. When all clauses are satisfied record the partial assignment, and remove any recorded assignment extending another one. The verifier specified below checks that the resulting inclusion-minimal assignments for each $d$ are precisely the table and its reflected classes. In particular, this check is exhaustive over all positive starts, without a sampling step.

\emph{Separation of obstructed gaps.} Call a gap obstructed if no spare even coprime to both endpoints exists. For an obstructed central gap, we will use it together with the two immediately neighboring gaps. The boundary margin ensures these neighbors exist: before the first reserved odd and after the last reserved odd there are at least two retained odds. The three-gap regions belonging to distinct obstructed gaps cannot overlap in a gap. Indeed, two obstructed gaps of widths $2d$ and $2e$ can have central run costs $\lfloor(d-1)/2\rfloor$ and $\lfloor(e-1)/2\rfloor$ summing to at most ten only when $d,e\in\{8,11\}$. If the two regions overlap in a gap, the central gaps are adjacent or have exactly one intervening gap. Their left endpoints differ by $2(d+g)$, where $g=0$ for adjacent gaps, and otherwise $2g$ is the width of the intervening gap. Its run cost bounds $g$ by
\[
 0\le g\le 2\left(10-\lfloor(d-1)/2\rfloor-\lfloor(e-1)/2\rfloor\right)+2.
\]
For $d,e\in\{8,11\}$ the congruences from the table on the four primes $3,5,7,11$ would give
\[
 2(d+g)\equiv R_p(e)-R_p(d)\pmod p
 \qquad(p=3,5,7,11),
\]
where $R_p(d)$ and $R_p(e)$ are the residues for the respective classes, allowing either reflection. The least possible nonnegative value of $g$, over the four combinations of signs, is respectively $110,322,322,363$ for $(d,e)=(8,8),(8,11),(11,8),(11,11)$, by the Chinese remainder theorem modulo $1155$. Each exceeds the permitted upper bound (respectively $10,6,6,2$). This proves the required separation.

\emph{Local repairs.} For an obstructed gap from $x$ to $x+2d$, write the two outer retained odds as $x-2l$ and $x+2d+2r$. Use offsets from $x$. The local retained odd labels have offsets $-2l,0,2d,2d+2r$, and all the other even offsets between these four are reserved odds. Necessarily $l,r\ge1$ and
\begin{equation}\label{eq:ten-alpha-profile-budget}
 \lfloor(l-1)/2\rfloor+\lfloor(r-1)/2\rfloor
 \le10-\lfloor(d-1)/2\rfloor .
\end{equation}
For each unreflected residue class in the table and every pair $(l,r)$ satisfying~\eqref{eq:ten-alpha-profile-budget}, the supplementary certificate \texttt{anc/hosts/gap\_repair10.json} supplies a finite residue decision tree. At each internal node, the residues modulo a new prime partition its full residue set. Each terminal node gives a path of seven offsets: it starts at $-2l$ and ends at $2d+2r$, visits the four retained odds in some order, and uses three distinct even labels between them. It also specifies a complete matching of the reserved odds to all the other even labels. When there is one spare even in each of the three gaps, the matching can be implicit, using consecutive partners as in the first paragraph. Otherwise explicit matching pairs are supplied. The test for every path or matching edge with offsets $u,v$ is that each prime dividing $|u-v|$ has a permitted residue set for $x$ excluding $-u$ modulo that prime. This proves coprimality for all integers satisfying the terminal-node conditions. For reflected classes, interchange $l,r$, apply the unreflected class to $-x-2d$, negate the labels and reverse the path; the resulting offsets are reflected by $u\mapsto2d-u$. This preserves the matching and the edge conditions.

The independent integer verifier \texttt{anc/hosts/verify\_gap\_repair10.py} checks the full classification of gap widths, separation of the obstructed classes, completeness of the 348 profiles in~\eqref{eq:ten-alpha-profile-budget}, each partition of residues, the label partition at all 568 terminal nodes, and the 14130 path and matching edges. Nine terminal nodes use explicit, not necessarily consecutive, matching pairs. In particular the certificate checks a finite family of congruence implications rather than testing particular interval starts.

Process each obstructed gap together with its two neighbors by this local repair. By separation, two repaired intervals may meet at a retained odd endpoint but cannot share any interior label. On all remaining gaps use the single-spare-even construction. Concatenate the residual paths at their shared retained odd endpoints. If the original interval begins or ends with an even label, place it next to its consecutive retained boundary odd. All reserved odds get distinct coprime even partners, and the remaining labels occur exactly once on the required path.
\end{proof}

\begin{proposition}[Completion for independence number at most ten]\label{prop:ten-alpha-completion}
Let $G$ be a nonempty graph with $\alpha(G)\le10$ and $M=\rho_{\rm int}(G)$. Every interval of length at least $2M+8$ admits a coprime injection of $G$ into its interior odd labels, distinct coprime even partners for all core labels, and a coprime path on the remaining labels between the interval endpoints.
\end{proposition}
\begin{proof}
As in Proposition~\ref{prop:four-alpha-completion}, transfer an auxiliary interval injection of length $M$ onto the $M$ odd labels of the interior interval of length $2M$ by the Chinese remainder theorem, retaining margins of at least four. A run of $r$ selected consecutive odd labels corresponds to $r$ consecutive selected auxiliary integers, of which at least $\lfloor r/2\rfloor$ are even. All selected even auxiliary labels together label an independent set, so the sum of the run costs is at most $\alpha(G)\le10$. Apply Lemma~\ref{lem:ten-alpha-gap-completion}. The consecutive-partner requirement of Proposition~\ref{prop:four-alpha-completion} is relaxed here; for an attached leaf only coprimality with its core label is needed.
\end{proof}

For a graph $G$ let $L_5(G)$ be the least integer $L$ for which every interval of $L$ consecutive positive integers admits an injective coprime labeling of $G$ entirely by odd labels, whose image contains no six consecutive odd integers. This is a constrained interval-injection threshold, not the order of a uniformly prime host.

\begin{proposition}[Bounds for the gap-controlled threshold]\label{prop:gap-controlled-threshold}
With $M=\rho_{\rm int}(G)$ and $n=|V(G)|$,
\[
 \max\{M,2n\}\le L_5(G)\le4M.
\]
If $\alpha(G)\le2$, then $L_5(G)\le2M$.
\end{proposition}
\begin{proof}
The lower bounds follow by restriction and by considering an interval starting with an even integer. For the upper bound, take a progression of $M$ odd labels $u+4i$, $0\le i<M$, contained in any interval of length $4M$. Choose a positive integer $B$ by the Chinese remainder theorem with $4B\equiv u\pmod p$ for every odd prime $p<4M$. Transfer an injection into $[B,B+M-1]$ to this progression. A common prime on an edge would be odd and smaller than $4M$, and would divide both auxiliary labels, a contradiction. No two terms of the transferred progression are consecutive odds.

If $\alpha(G)\le2$, use any interval of length $2M$ and its full odd progression $u+2i$, $0\le i<M$. Impose $2B\equiv u\pmod p$ for the odd primes $p<2M$ and transfer as before. Six consecutive odd labels in the image would correspond to six consecutive auxiliary labels in the image of the original injection. Three of these would be even, labeling three pairwise nonadjacent vertices, which is excluded by the independence-number bound.
\end{proof}

\begin{theorem}[Orbit-sensitive transfer with short gaps]\label{thm:gap-controlled-host}
Let $G$ be connected, let $O$ be an automorphism orbit of its vertices, put $s=|O|$, $a=\alpha(G[O])$, and write $L=L_5(G)$. If $\alpha(G)\le10$, one may alternatively take $L=2\rho_{\rm int}(G)$. Define
\[
 E(L,s,a)=\frac{\log(2L)}{\log\log(3L)}+
 \frac{aL}{s\log(2L)}.
\]
There are absolute constants $C_1,C_2$ such that, for sufficiently large $L$, if
\[
 s\ge C_1 a\log\log(3L),
\]
then for every integer $N$ with $L+C_2 E(L,s,a)\le N\le4L$ there is a connected uniformly prime induced extension of $G$ of order $N$, with no new cycle. A prescribed vertex in $O$ gains two neighbors and every other core vertex gains one. In particular,
\[
 h(G)\le L+C_2 E(L,s,a)+O(1).
\]
\end{theorem}
\begin{proof}
Fix $v_0\in O$ and write $n=|V(G)|$. Choose $T=\lceil K E(L,s,a)\rceil$ for a sufficiently large absolute constant $K$, and let $D=N-4T$. Taking $C_2$ sufficiently large in terms of $K$ ensures $D\ge L+8\ge2n+8$.

As in Theorem~\ref{thm:near-clique-host}, use an auxiliary host consisting of the core, one leaf at every core vertex, a cycle with a bare arc of $D-2n$ vertices and a second arc of $2T$ vertices with one leaf at each, and one edge from $v_0$ to the vertex $\zeta$ at position $T+1$ of the second arc. This graph has order $N$ and its structure does not depend on the label interval.

Divide any interval of length $N$ into a left reservoir of $2T$ labels, a main block $[b,t]$ of length $D$, and a right reservoir of $2T$ labels. When $L=L_5(G)$, use a gap-controlled odd injection of $G$ in $[b+4,b+L+3]$, which is at distance at least four from the boundaries. Lemma~\ref{lem:short-gap-completion} labels the core leaves and the bare arc from $b$ to $t$. When using the alternative $L=2\rho_{\rm int}(G)$ for $\alpha(G)\le10$, use Proposition~\ref{prop:ten-alpha-completion} directly in the main block instead of the gap-controlled injection and short-gap completion. Pair the labels of each reservoir consecutively; order the odd labels of the right reservoir from its smallest odd to a different odd $w$, and those of the left reservoir from a chosen odd $z$ different from its largest odd to that largest odd. Lemma~\ref{lem:flexible-endpoint} supplies these traversals with odd differences two or four. Use the even partners on the leaves of the second arc, with the edge between $w$ and $z$ joining the two traversals. This places $z$ at $\zeta$. The two junctions with the bare arc have difference one or have odd endpoints at difference two.

Let $S_O$ be the core labels assigned to vertices of $O$. Choose $w,z$ independently uniformly from the $T-1$ allowed odds of their respective reservoirs, and $u$ independently uniformly from $S_O$. Paragraph~\ref{par:host-reservoir} gives probability less than $2/3$ that $w,z$ are not coprime, uniformly for $N\le4L$ and sufficiently large $K$. Any prime dividing labels at vertices of $O$ does so at no more than $a$ vertices, since these form an independent set in $G[O]$. Thus
\[
 \Pr(\gcd(u,z)>1)
 \le\frac{a}{s}\sum_{\substack{3\le p<N\\p\text{ prime}}}
 \left(\frac1p+\frac1{T-1}\right)
 \ll \frac{a\log\log(3L)}{s}+
       \frac{aL}{sT\log(2L)}.
\]
Here common primes are odd and smaller than $N$, since the labels are distinct, and the last inequality follows from Mertens' and Chebyshev's estimates with $L\le N\le4L$. For sufficiently large absolute $C_1$ and $K$, this probability is less than $1/3$. Hence there is a choice making both joining edges coprime. By an automorphism of $G$ sending $v_0$ to the vertex given label $u$, permute the core labels together with their respective leaf labels to place $u$ at $v_0$. This preserves all core and leaf edges and makes $v_0\zeta$ coprime.

Delete the fixed edge joining the end of the bare arc to the beginning of the second arc. The resulting host is connected, induces $G$, and each edge outside the core is a bridge. The prescribed degree increments hold. Finally $E(L,s,a)=o(L)$ uniformly, since $a\le s$. Thus the specified order range is nonempty for large $L$, and its smallest integer gives the bound on $h(G)$.
\end{proof}

\begin{corollary}[Factor-two transfer for dense symmetric cores]\label{cor:factor-two-symmetric}
For a connected graph $G$ of independence number at most ten, let $M=\rho_{\rm int}(G)$ and let $s$ be the size of an automorphism orbit. There are absolute constants $C,M_0$ such that, if $M\ge M_0$ and $s\ge C\log\log(3M)$, then
\[
 h(G)\le2M+O\left(
 \frac{\log(2M)}{\log\log(3M)}+\frac{M}{s\log(2M)}\right).
\]
In particular, for connected vertex-transitive graphs of independence number at most ten, the estimate is $h(G)\le2M+O(\sqrt M)$ as $n=|V(G)|\to\infty$.
\end{corollary}
\begin{proof}
Apply Theorem~\ref{thm:gap-controlled-host} with its alternative $L=2M$, justified by Proposition~\ref{prop:ten-alpha-completion}, and observe that $a\le10$. In the vertex-transitive case $s=n$ and $M\le H_c(n)\ll n^2\log^2(2n)$; also $M\ge n$. Consequently the orbit hypothesis holds for large $n$ and $M/(n\log(2M))\ll\sqrt M$, as required.
\end{proof}

This applies, for example, to complements of cycles and to connected complements of vertex-transitive graphs of clique number at most ten. In particular, let $G$ be the complement of the ninth power of $C_n$, $n\ge28$. It is vertex-transitive and connected, since the cyclic steps ten and eleven are available in $G$ and generate the cyclic group. The ninth power has clique number ten: after rotating one vertex to zero, every other vertex of a clique lies in the signed range $[-9,9]$. Two extreme signed positions on opposite sides of zero have distance at most 18, and the complementary cyclic distance exceeds nine, so their ordinary distance must be at most nine. Hence the clique lies within a ten-position arc, which also attains the bound. Thus $\alpha(G)=10$ in this infinite family. The orbit condition is needed by the attachment argument, not by the short-gap completion lemma. For arbitrary connected cores the factor-three result in Theorem~\ref{thm:interval-fixed-transfer} remains available; the present result does not assert a universal factor-two bound.

\begin{corollary}[Largest cliques of uniformly prime graphs]\label{cor:up-clique-growth}
Let $W^{\rm conn}(N)$ and $W(N)$ be the largest clique numbers of connected and unrestricted uniformly prime graphs of order $N$, respectively. For all sufficiently large $N$,
\[
 \frac{\sqrt N}{\log N}\ll W^{\rm conn}(N)
 \le W(N)\le c(N)\ll\frac{N\log\log N}{(\log N)^2\log\log\log N},
\]
where $c(N)$ is defined in Section~\ref{sec:prime-cover-chromatic}. The same lower and upper bounds hold for the maximal chromatic numbers of connected and unrestricted uniformly prime graphs of order $N$ (omitting the middle inequality involving $c(N)$ for chromatic numbers).
\end{corollary}
\begin{proof}
Use Theorem~\ref{thm:polynomial-extension} with $G$ a complete graph of order $\lfloor c\sqrt N/\log N\rfloor$ for the lower bound. Every uniformly prime graph embeds as a spanning subgraph of every interval coprimality graph, hence $W(N)\le c(N)$. Apply Corollary~\ref{cor:uniform-clique-window} for the final bound. The chromatic lower bound follows from the clique construction and the upper bound from Theorem~\ref{thm:asymptotic-clique-obstruction}.
\end{proof}

\section{Pointwise transfer for complete cores}\label{sec:point476}

We remove the shift from $H_c(n+1)$ to $H_c(n)$ by allowing two
bare clique vertices. A variable number of leaf labels is transferred
to a fixed vertex outside the clique.

\begin{lemma}[One even clique label]\label{lem:even476}
In a positive integer interval let $S$ be a pairwise coprime set at
distance at least 60 from each endpoint. One can leave $b\in\{0,1,2\}$
members of $S$ bare and give each other member a distinct coprime
partner outside $S$, so that all remaining labels form a coprime
path between the interval endpoints. All but at most 40 partners
are consecutive to their roots. The construction depends only on
the interior containing $S$ and is unchanged, apart from consecutive
end segments, when the endpoints vary with these margins.
\end{lemma}
\begin{proof}
Retain the odd labels outside $S$. Between successive retained odds
$x,y=x+2d$ we have $d\le6$, since six consecutive odd roots would
include two multiples of three. In an ordinary gap use
Lemma~\ref{lem:short-gap-completion}, leaving one even bridge
$x+1$ or $y-1$ and pairing the interior odd roots consecutively.
This proves the assertion if there is no even root.

Let the even root $e$ lie between $x,y$. If $\gcd(x,y)=1$, leave
$e$ bare and go directly from $x$ to $y$. Pair the odd roots before
$e$ to the left and those after it to the right. Otherwise $d=3$
or $5$, and $d$ divides both endpoints. If an extreme bridge
different from $e$ works, use it, leaving $e$ and the odd root
formerly partnered to $e$ bare. Thus only $e=x+1$ or $y-1$ remains.

Here is the finite part of the proof. Write the four successive
retained odds as $w,x,y,v$ and subtract $w$, obtaining
\[
 O=(0,2l,2l+2d,B),\qquad B=2(l+d+r),\quad 1\le l,r\le6.
\]
Write $E=e-w$ and $A=\{0,2,\ldots,B\}\setminus O$ (using the entries
of $O$ as a set). In the certificate file \texttt{witnesses.json}
the fourth key field is $e-x$, so adding $2l$ gives $E=e-w$.
The root offsets are $A\cup\{E\}$. For each of
the $6^2\cdot2\cdot2=144$ profiles, perform the following test.
\begin{enumerate}
\item For each odd prime $p\le B$, forbid residues $w\equiv-i\bmod p$
when two distinct root offsets $i,j$ coincide modulo $p$. Impose
$w\equiv-2l\bmod d$. Discard inconsistent profiles.
\item Either leave $E$ bare or pair it with one of the two inner
entries of $O$, removing that entry from the list. In every resulting
gap $u,u'$ choose an odd offset $h$ strictly inside, different from
$E$, and use path $u,h,u'$. Match the members of $A$ in this gap
bijectively to its remaining odd offsets other than $E$.
When $E$ is bare, omit one member of $A$ in its gap from this
matching, namely the largest one below $\max(E,h)$.
This member exists since the two distinct odd offsets have an even
offset strictly between them.
\item Search these choices using only the currently fixed prime
residues to reject edges with a common divisor. For a successful
candidate and each edge $i,j$, recurse for each unfixed odd prime
$p\mid i-j$ at the residue $w\equiv-i\bmod p$ unless forbidden.
Require success in every child. The candidate itself covers all
remaining assignments.
\end{enumerate}
The implementation in \texttt{anc/transfer476/check.py} leaves 58
profiles and visits 538 nodes including their initial nodes, with
no failure. Each recursion fixes a new prime. Even divisors are
impossible since every tested edge has opposite parities, and larger
primes cannot divide a nonzero difference. Hence the test is exhaustive
by induction on the number of unfixed primes. All gaps outside this
block retain their ordinary treatment. The affected span is at most
34, and the margins guarantee the outer retained odds exist. Include
any even interval endpoint next to its consecutive odd neighbor.
\end{proof}

\begin{lemma}[Choice of an attachment label]\label{lem:choice476}
There is an absolute $K_0\ge1$ such that for each fixed $K\ge K_0$
the following holds. Put $M=H_c(n)$, $L=\log(2M)$ and
$T=\lceil K\sqrt M L^2\rceil$. In an interval
of length at most $4M$ take a progression of at least $T-5$ and at
most $T$ consecutive odd labels and a disjoint set of $m\ge n/2$
distinct labels. For large $n$ some progression label is coprime to
at least half the set.
\end{lemma}
\begin{proof}
By minimality, $c(M-1)<n$. Corollary~\ref{cor:uniform-clique-window}
at $M-1$ therefore gives $m\ge n/2\gg\sqrt M/L$.
For any fixed $K\ge1$ we have $\sqrt M\le T\le M$ for sufficiently
large $M$ depending on $K$. Sieve the progression by odd primes up to
$Y=T^{\delta/2}$ using Lemma~\ref{lem:uniform-interval-sieve}.
There remain $\gg T/\log T$ candidates. Write $a_p$ for the number
of set labels divisible by $p$. For $Y<U\le T$, each pair shares
only $O(1)$ primes exceeding $Y$ by its nonzero difference.
Thus $\sum_{U<p\le2U}a_p(a_p-1)=O(m^2)$, giving
$\sum_{U<p\le2U}a_p=O(U+m\sqrt U)$ by Cauchy--Schwarz.
The same holds at $U=Y$. Each such prime hits $O(T/U)$ progression
labels. Summing dyadically up to $T$ gives
$O(T\log T+mT/\sqrt Y)$ bad pairs. For $T<p<4M$ at most one
progression label is hit, so the contribution is at most
$\sum_{T<p<4M}(4M/p+1)=O(M)$ by Mertens' estimate.
Let $Z$ denote the number of sifted choices. The bounds
$Z\gg T/\log T$ and $\sum_{T<p<4M}1/p=O(1)$ have absolute constants,
the latter because $T\ge\sqrt M$. Also $\log Y\gg L$, so the bound
on shared prime divisors is absolute. Dividing the three contributions
by $mZ$, we obtain
\[
 \frac{\#\{\text{bad pairs among sifted choices}\}}{mZ}
 \ll \frac{(\log T)^2}{m}+\frac{\log T}{\sqrt Y}
       +\frac{M\log T}{mT}
 \ll \frac{L^3}{\sqrt M}+\frac{L}{M^{\delta/8}}+\frac{1}{K}.
\]
Choose $K_0$ so that the last contribution, including its absolute
constant, is less than $1/4$. For each fixed $K\ge K_0$ the first
two contributions sum to less than $1/4$ for large $n$. Averaging
over the sifted choices proves the assertion.
\end{proof}

\begin{theorem}[Pointwise clique transfer]\label{thm:point476}
There is an absolute constant $K\ge1$ such that, for $M=H_c(n)$
and all sufficiently large $n$, every even order
\[
 N\ge M+4\lceil K\sqrt M\log^2(2M)\rceil+122
\]
admits a connected
uniformly prime induced extension of $K_n$ with no new cycles.
In particular
\[
 M\le h(K_n)\le M+O(\sqrt M\log^2(2M)),\qquad
 \lim_{n\to\infty}\frac{h(K_n)}{H_c(n)}=1.
\]
\end{theorem}
\begin{proof}
For $N>3M$ apply Theorem~\ref{thm:minimax-host-equivalence}.
Otherwise take $K=K_0$ and use $T$ from Lemma~\ref{lem:choice476}.
The fixed graph has two bare clique vertices and a leaf at each
other clique vertex. Take a path with a middle segment of
$N-4T-2n$ vertices and two end segments of $T$ vertices each.
Give each end-segment vertex a leaf and the rightmost vertex two
further leaves. Join the leftmost vertex to a prescribed nonbare
clique vertex. This gives exactly $N$ vertices and only bridges
outside the core. The middle length is positive for large $n$
since $M\ge2n-2$ by parity.

Reflect the interval if needed to start even and end odd. Reserve
$2T$ labels at the left and initially $2T+2$ at the right.
The middle contains an interval of length $M$ with margins 60,
so choose $n$ pairwise coprime labels there. Apply
Lemma~\ref{lem:even476} and put $f=2-b$. Return the first $f$
labels of the right reserve to the middle. The middle path has
exactly
\[
 (N-4T-2+f)-(2n-b)=N-4T-2n
\]
vertices. We shall transfer $f$ of the assigned partners to the
rightmost vertex, making their former roots bare. This leaves
the middle path unchanged.

First complete the right segment and its transfers. We specify the order starting next to the middle.
When $f>0$, choose the final odd label from the options below by
Lemma~\ref{lem:choice476}, applied to the ordinary consecutive
partners of odd roots. There are at least $n-43$ such partners.
Transfer any $f$ of those coprime to the chosen label.
\begin{itemize}
\item For $f=2$ the $2T$ labels start even. Pair consecutively,
use the odds starting at the smallest, and finish at any other odd
by Lemma~\ref{lem:flexible-endpoint}. The first step from the
middle has difference two between odds.
\item For $f=0$ the $2T+2$ labels start even. Pair the first $2T$
as above and traverse their odds increasingly. The final two labels
give the extra leaves by differences one and two. The junction
again has difference two between odds.
\item For $f=1$ the $2T+1$ labels start odd. Index the odds by
$0,\ldots,T$ and finish at $i$ with $2\le i\le T-3$.
Use index $i+1$ as the extra local leaf. Pair the odds before
that index with their following evens and those after it with
their preceding evens. Traverse $0,\ldots,i-2$, jump to $i+2$,
traverse $[i+2,T]$ ending at $i+3$ by
Lemma~\ref{lem:flexible-endpoint}, then visit $i-1,i$.
Both long jumps have index difference four and label difference
eight. The junction with the middle is consecutive.
\end{itemize}
With the transfers fixed, pair consecutive labels on the left and
use the odds as path labels.
Starting at the largest odd next to the middle, end at any other
odd by Lemma~\ref{lem:flexible-endpoint}. Steps of two or four
between odds are coprime. By Lemma~\ref{lem:choice476} choose this
endpoint coprime to a nonbare odd root and assign that root
to the prescribed attachment vertex. At least $n-3$ nonbare odd roots
remain, and the right and left candidate progressions used in the lemma
have $T-1$ or $T-4$ terms.

These choices realize the same graph because the clique vertices
can be permuted freely. Rounding the threshold up to an even
integer and restricting any host labeling to its clique proves
the two bounds and the limit.
\end{proof}

\chapter{Color-sensitive and sparse extensions}\label{nav:chap:refined-extension}

\section{Chromatic and color-class-sensitive induced extensions}\label{nav:sec:colored-extensions}
The polynomial-order construction can be combined with prime separation whenever a proper coloring of the prescribed graph is available. We first recall the balanced chromatic scale, then use the individual class sizes and the refined weighted separation theorem to sharpen it.

\begin{theorem}[Near-linear extensions of bounded-chromatic cores]\label{thm:colored-augmentation}
Fix an integer $r\ge2$. There is a constant $C_r>0$ such that every connected $r$-colorable graph $G$ of order $n\ge2$ has a uniformly prime induced extension of every order
\[
 N\ge C_r n(\log(2n))^{1-1/r}
\]
which satisfies all the structural conclusions of Theorem~\ref{thm:polynomial-extension}. In particular, it is cycle-preserving, each original vertex acquires exactly one new neighbor, and all but one of the original vertices receive a single pendant leaf. If $G$ is a tree, the extension is a tree.
\end{theorem}
\begin{proof}
Fix a proper coloring of $G$ using at most $r$ colors, allowing empty color classes, and a distinguished original vertex $v$. For even $N$, use exactly the graph construction of Theorem~\ref{thm:polynomial-extension}: take a power-of-two block of length $L\in[N/4,N/2]$ and a second block of length $N-L$. The graph has a degree-one rooted corona at $v$, one leaf at every other original vertex, and a remaining corona connected to the first. It suffices to choose a label of residue $7\bmod30$ for $v$ in the first block, and odd labels of residue $1\bmod4$ for the other $n-1$ vertices in the second block, outside the first and last four positions of both blocks, with coprime labels on the original edges.

Apply the reduced-residue version of simultaneous prime separation, Corollary~\ref{cor:sep-residue}, to the two blocks with the respective residue conditions. It gives $\gg_r N/(\log N)^{1-1/r}$ candidates of each prime color in each block. Choose the label of $v$ with the color of $v$ in the fixed graph coloring. In the second block choose the labels for the remaining vertices from the respective color sets. Although these sets can overlap, the selection is possible greedily whenever each has at least $n+8$ candidates; the exclusions take at most eight positions. This holds with $n\le c_rN/(\log N)^{1-1/r}$ for sufficiently small $c_r>0$. Adjacent original vertices have different colors, and their labels are odd. Any common odd prime would be less than $N$ and would have both colors, which is impossible.

The labeling of the attached coronas and leaves now follows exactly the construction in Theorem~\ref{thm:polynomial-extension}. The odd-order case uses its one-vertex padding. The numerical condition holds for every $N\ge C_r n(\log(2n))^{1-1/r}$ on increasing $C_r$: the function $N/(\log N)^{1-1/r}$ is eventually increasing, and its value at the proposed threshold divided by $n$ tends uniformly to infinity as $C_r$ grows. The structural assertions, including the tree assertion, follow from the same cycle-preserving construction.
\end{proof}

\begin{corollary}[Sharp worst-case augmentation for bounded chromatic number]\label{cor:sharp-colored-augmentation}
Fix $r\ge2$. For connected $n$-vertex graphs that are $r$-colorable, the worst-case value of the induced augmentation number $\mu(G)$ has order
\[
 \Theta_r\!\left(n(\log n)^{1-1/r}\right).
\]
In particular, for the balanced complete $r$-partite graph $K_{m,\ldots,m}$ with $r$ parts of size $m$,
\[
 \mu(K_{m,\ldots,m})=\Theta_r\!\left(m(\log m)^{1-1/r}\right).
\]
For $r=2$ this determines the order of $\mu(K_{m,m})$ as $m\sqrt{\log m}$.
\end{corollary}
\begin{proof}
The upper bound follows from Theorem~\ref{thm:colored-augmentation}. For the lower bound, a uniformly prime host of order $N$ containing the balanced complete $r$-partite graph has in every labeling $r$ disjoint mutually cross-coprime sets, each of size $m$. The product bound of Theorem~\ref{thm:sharp-multipartite} gives
\[
 m^r\ll_r N^r/(\log N)^{r-1}.
\]
Since $N\ge rm$, it follows that $N\gg_r m(\log m)^{1-1/r}$. Subtracting the original order $rm$ does not alter this lower-bound order. For every sufficiently large $n$, take the complete $r$-partite graph with part sizes differing by at most one, which contains $K_{\lfloor n/r\rfloor,\ldots,\lfloor n/r\rfloor}$; the identical argument gives the worst-case lower bound.
\end{proof}

\subsection{Extensions sensitive to the sizes of the color classes}

Let $G$ have a fixed proper coloring with $r\ge2$ nonempty independent color classes of sizes $n_1,\ldots,n_r$, and write $n=\sum_jn_j$. Put
\[
 \mathcal H(n_1,\ldots,n_r)
 =\max\left\{n,\ \max_{\varnothing\ne J\subseteq\{1,\ldots,r\}}
 \left(\prod_{j\in J}n_j\right)^{1/|J|}
 (\log(2n))^{1-1/|J|}\right\}.
\]
The maximum can equivalently be evaluated by sorting the sizes in decreasing order and taking the initial subsets of each possible cardinality. In particular, $n\le\mathcal H\le n(\log(2n))^{1-1/r}$ for $r$ fixed, and the balanced case has the order of the upper endpoint.

\begin{theorem}[Color-class-sensitive induced extensions]\label{thm:unbalanced-extension}
Fix $r\ge2$. Every connected graph $G$ with the specified proper coloring has a uniformly prime induced extension of every order
\[
 N\ge C_r\mathcal H(n_1,\ldots,n_r)\exp(C_r\Lambda(n)),
\]
with all the structural properties of Theorem~\ref{thm:polynomial-extension}. If the inequalities in Lemma~\ref{lem:part-size-allocation} with $H=\mathcal H$ and $L=\log(2n)$ admit weights all but at most one of which are at least a fixed $\eta>0$, the sufficient threshold is $N\ge C_{r,\eta}\mathcal H$, with no loss. This applies in particular to $r=2$, giving the sufficient threshold
\[
 N\ge C\left(n_1+n_2+\sqrt{n_1n_2\log(2(n_1+n_2))}\right).
\]
\end{theorem}
\begin{proof}
Write $L_0=\log(2n)$ and $H=\mathcal H(n_1,\ldots,n_r)$. Lemma~\ref{lem:part-size-allocation} gives weights $\theta_j$ such that $n_j\le H L_0^{-(1-\theta_j)}$. For even $N$ use the two-block fixed graph of Theorem~\ref{thm:polynomial-extension}, with reduced classes $7\bmod30$, $1\bmod4$ and boundary exclusions of four positions. By Theorem~\ref{thm:pattern-averaged-separation}, the supply in each prescribed block is at least
\[
 c N (\log N)^{-(1-\theta_j)}e^{-C\Lambda(N)}
\]
for every color $j$. Take $N_0=A H\exp(B\Lambda(n))$ with fixed $A,B$ to be chosen. Since $n\le H\le n L_0$ and $\Lambda(n)=o(\log n)$, for fixed $A,B$ and sufficiently large $n$ we have $N_0\le n^2$, so $\log N_0\le2L_0$ and $\Lambda(N_0)\le2\Lambda(n)$. The latter follows directly from the definition and $\log\log(2N_0)\le\log\log(2n)+O(1)$. Hence the supply at $N_0$ is at least
\[
 (c/2) A n_j\exp((B-2C)\Lambda(n)).
\]
Choose $B>2C$ and $A$ sufficiently large so that the supply is at least $rn_j+8$ for each color. The function $N(\log N)^{-\beta}e^{-C\Lambda(N)}$ is eventually increasing, uniformly in $\beta\in[0,1]$: its logarithmic derivative after multiplication by $N$ is $1-\beta/\log N-CN\Lambda'(N)=1-o(1)$ by the explicit definition of $\Lambda$. Thus the bound holds for all larger $N$. Finitely many smaller core orders can be covered by an enlarged threshold constant, using the polynomial-order extension theorem if necessary. Under the loss-free hypothesis use the stronger part of Theorem~\ref{thm:weighted-separation} with the original weights; the same calculation at $N_0=AH$ without the exponential loss gives the required supply.

Assign the distinguished original vertex a label of its color in the first block, and choose the others in the second block by processing classes in nondecreasing order of $n_j$. Before class $j$ at most $(r-1)n_j$ labels have been selected in that block, so the supply $rn_j+8$ suffices after the boundary exclusions. Across each original edge distinct colors give coprime labels. The remaining rooted-corona labeling of Theorem~\ref{thm:polynomial-extension} applies, on increasing constants to ensure the block lengths and the odd-order padding. This proves all assertions.
\end{proof}

The loss $\exp(O_r(\Lambda(n)))$ is $(\log\log n)^{o(1)}$, and in particular is smaller than $\exp(C\sqrt{\log\log n})$ for every fixed $C>0$ as $n\to\infty$.

\begin{corollary}[Sharp host order for all complete bipartite cores]\label{cor:unbalanced-bipartite-host}
For positive integers $a,b$, write $n=a+b$. The minimum order of a connected uniformly prime graph containing $K_{a,b}$ as an induced subgraph is
\[
 \Theta\left(n+\sqrt{ab\log(2n)}\right),
\]
with absolute implied constants, uniformly in $a,b$. The upper bound is attainable with degree increase exactly one at each original vertex and with no new cycles. In particular every bipartite graph with a specified bipartition of sizes $a,b$ and $\min(a,b)=O(n/\log(2n))$ has a linear-order extension if it is connected.
\end{corollary}
\begin{proof}
Every uniformly prime host of order $N$ has $N\ge n$. In a prime labeling the two sides of $K_{a,b}$ form cross-coprime label sets, so Theorem~\ref{thm:sharp-multipartite} yields $ab\ll N^2/\log N$. Hence $N\gg\sqrt{ab\log(2n)}$, using $N\ge n\ge2$ and changing constants for bounded orders. The two-color assertion of Theorem~\ref{thm:unbalanced-extension} proves the matching upper bound, and also the assertion for arbitrary connected bipartite cores with those part sizes.
\end{proof}

\begin{corollary}[Sharp multipartite profiles with one exceptional size]\label{cor:sharp-tripartite}
Let $L=\log(2n)$, where $n$ is the order of the specified core.
\begin{enumerate}
\item Fix $0<\zeta<1$. For $1\le a\le b\le c$, if $b\ge c/L^{1-\zeta}$, the minimum connected uniformly prime induced host order of $K_{a,b,c}$ is
\[
 \Theta_\zeta\!\left(\max\{n,\sqrt{bc\,L},(abc)^{1/3}L^{2/3}\}\right).
\]
\item For each fixed $r\ge3$, the minimum host order of $K_{m,\ldots,m,\ell}$, with $r-1$ equal parts of size $m$ and $1\le\ell\le m$, is
\[
 \Theta_r\!\left(\max\{n,mL^{1-1/(r-1)},(m^{r-1}\ell)^{1/r}L^{1-1/r}\}\right).
\]
\end{enumerate}
In both cases the upper bounds have degree increase one at each original vertex and no new cycles.
\end{corollary}
\begin{proof}
The lower bounds follow from Theorem~\ref{thm:sharp-multipartite} applied to every subset of parts and $N\ge n$. The maxima displayed are precisely $H=\mathcal H$ in the respective cases. For (1), the assumption on $b$ gives
\[
 \frac{H}{b}\le
 \max\{3L^{1-\zeta},L^{1-\zeta/2},L^{1-\zeta/3}\}
 \le 3 L^{1-\zeta/3}.
\]
Indeed $n/b\le3c/b$, $\sqrt{bcL}/b=\sqrt{(c/b)L}$, and $(abcL^2)^{1/3}/b\le((c/b)L^2)^{1/3}$. A pair involving $a$ cannot exceed the pair $b,c$. Thus for large $n$ the feasibility lower bounds $1-\log(H/b)/\log L$ and $1-\log(H/c)/\log L$ are both at least $\zeta/6$. In (2), every subset of $j$ parts has geometric mean at most $m$ and $L^{1-1/j}\le L^{1-1/r}$, while $n\le rm$, so $H/m\le rL^{1-1/r}$, so each of the $r-1$ equal large parts has feasibility lower bound at least $1/(2r)$ for large $n$. Lemma~\ref{lem:part-size-allocation} supplies weights meeting these lower bounds. The loss-free part of Theorem~\ref{thm:unbalanced-extension} gives the stated upper orders; finitely many small values of $n$ can be absorbed into the constants.
\end{proof}

\begin{corollary}[One large and several small parts]\label{cor:multiple-small-parts}
Fix $r\ge3$ and $A>0$. Let $G$ be a connected graph with an $r$-coloring whose largest class has size $m$ and every other class has size at most $A m/\log(2m)$. Then, for all sufficiently large $m$, it has degree-one, cycle-preserving uniformly prime induced extensions of every order at least
\[
 C_{r,A}m\exp(C_r\Lambda(m)).
\]
In particular, for $G_m=K_{\lfloor m/\log m\rfloor,\lfloor m/\log m\rfloor,m}$ the minimum host order $h(G_m)$ satisfies
\[
 m\le h(G_m)\ll m\exp(C\Lambda(m))
       =m(\log\log m)^{o(1)}
       \quad(m\to\infty).
\]
\end{corollary}
\begin{proof}
The total order is $n\asymp_r m$. A product of any $j$ part sizes is $O_{r,A}(m^j/(\log(2m))^{j-1})$, since at most one of those parts is large. Thus the subset-product scale satisfies $\mathcal H\asymp_{r,A}m$. Also $\Lambda(n)\asymp\Lambda(m)$. The result follows from Theorem~\ref{thm:unbalanced-extension}; the lower bound for $G_m$ is simply its order.
\end{proof}

For complete multipartite graphs with fixed $r$, the same product bound applied to every subset of parts gives a general lower bound $\Omega_r(\mathcal H)$ on host order. Theorem~\ref{thm:unbalanced-extension} therefore determines the order up to a factor $\exp(O_r(\Lambda(n)))$, and gives matching order in the loss-free cases. For $r=2$ and $ab\log n/n^2\to\infty$, subtracting $n$ also gives $\mu(K_{a,b})=\Theta(\sqrt{ab\log n})$. When the minimum host has order $\Theta(n)$, the host-order theorem by itself does not give a linear lower bound on the number of added vertices.

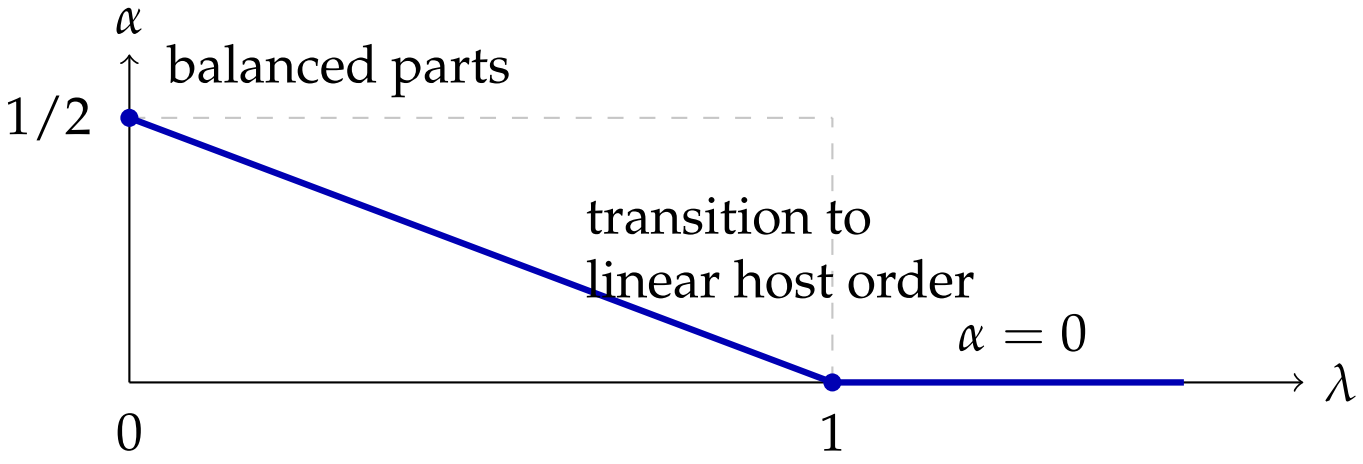
\begin{figure}[htbp]
\centering
\begin{tikzpicture}[x=4.65cm,y=3.5cm,font=\small]
\draw[->] (0,0)--(1.67,0) node[right] {$\lambda$};
\draw[->] (0,0)--(0,.62) node[above] {$\alpha$};
\draw[gray!45,dashed] (0,.5)--(1,.5);
\draw[gray!45,dashed] (1,0)--(1,.5);
\draw[very thick,blue!70!black] (0,.5)--(1,0)--(1.5,0);
\fill[blue!70!black] (0,.5) circle (1.7pt);
\fill[blue!70!black] (1,0) circle (1.7pt);
\node[anchor=east] at (-.025,.5) {$1/2$};
\node[anchor=north] at (0,-.02) {$0$};
\node[anchor=north] at (1,-.02) {$1$};
\node[anchor=south west,align=left] at (.025,.5) {balanced parts};
\node[anchor=south west,align=left] at (.62,.12) {transition to\\linear host order};
\node[anchor=south,align=center] at (1.27,.02) {$\alpha=0$};
\end{tikzpicture}
\caption[Host-order exponent for unequal bipartite cores]{Sharp host-order exponent for $K_{a,b}$ with $a+b=n$ and $a\asymp n/(\log n)^\lambda\le b$, for fixed $\lambda\ge0$. Corollary~\ref{cor:unbalanced-bipartite-host} gives order $\Theta(n(\log n)^\alpha)$, where $\alpha=\max\{(1-\lambda)/2,0\}$.}
\label{fig:unbalanced-host}
\end{figure}

\subsection{Vertex-cover-sensitive extensions}

\begin{theorem}[Vertex-cover-sensitive induced extensions]\label{thm:cover-sensitive-extension}
Let $G$ be a connected graph of order $n\ge2$, with minimum vertex-cover size $t$. There is an absolute constant $C$ such that every order
\[
 N\ge C\bigl(n+t^2(\log(t+2))^2\bigr)
\]
admits a uniformly prime induced extension satisfying the cycle and degree conditions of Theorem~\ref{thm:polynomial-extension}, with the distinguished original vertex chosen in a minimum vertex cover. In particular, the host order is $O(n)$ whenever $t=O(\sqrt n/\log n)$.
\end{theorem}
\begin{proof}
Fix a vertex cover $U$ of cardinality $t\ge1$ and distinguish one of its vertices. For even $N$ use the two-block graph construction of Theorem~\ref{thm:polynomial-extension}, taking the constant in the host threshold sufficiently large that $N\ge8n$ and the remaining corona has at least two backbone vertices. Apply Lemma~\ref{lem:cover-roots} with one distinguished block, using residue $7\bmod30$ in the first block and $1\bmod4$ in the second, with the same exclusions as in that theorem. Choose the $t$ pairwise coprime root labels for vertices of $U$, including the distinguished one, and choose $n-t$ further labels for $V(G)\setminus U$, all in the second block. The outside vertices form an independent set, so all original edges have coprime endpoint labels. The corona and leaf labeling now proceeds exactly as in Theorem~\ref{thm:polynomial-extension}; odd orders are padded in the same way.

The conditions $t\le c_1\sqrt N/\log N$ and $n-t\le c_2N$ hold throughout the displayed range on choosing $C$ sufficiently large, by the threshold estimate of Corollary~\ref{cor:polynomial-mu} applied to $t$ (and the linear term in $n$). The first and last pairs are retained in the second block, and the degree and cycle conclusions follow from the fixed graph construction.
\end{proof}

For comparison, for $K_{a,b}$ the vertex-cover method gives a host of order
\[
 O\left(a+b+\min(a,b)^2(\log(\min(a,b)+2))^2\right),
\]
or the bound $O((a+b)\sqrt{\log(a+b)})$ of Theorem~\ref{thm:colored-augmentation}, whichever is smaller. The sharper uniform bipartite host-order result is Corollary~\ref{cor:unbalanced-bipartite-host}; the vertex-cover bound is still applicable without a bipartite hypothesis. The vertex-cover bound is linear for stars and extends them to uniformly prime trees. It does not assert uniform primality of the star itself or a bounded number of added vertices.

\subsection{Combining exceptional roots with weighted color classes}

The methods of exceptional-root selection and prime separation can be combined. This permits more than one very small multipartite class without requiring a separate positive allocation of small primes to each such class.

\begin{theorem}[Exceptional-root and color-class extension bound]\label{thm:hybrid-extension}
Let $G$ be a connected graph of order $n\ge2$, and let $U\subset V(G)$ have cardinality $m$, with $G-U$ admitting a fixed proper coloring by $s\ge1$ nonempty classes of sizes $n_1,\ldots,n_s$. Put $L=\log(2n)$ and
\[
 H_0=\max\left\{n,\max_{\varnothing\ne J\subseteq\{1,\ldots,s\}}
 \left(\prod_{j\in J}n_j\right)^{1/|J|}L^{1-1/|J|}\right\}.
\]
Suppose that when $s\ge2$ the inequalities in Lemma~\ref{lem:part-size-allocation} with $H_0,L$ admit weights of which all but at most one are at least a fixed $\eta>0$. Then with a constant depending only on $s,\eta$, every order
\[
 N\ge C_{s,\eta}\bigl(H_0+m^2(\log(m+2))^2\bigr)
\]
admits a uniformly prime induced extension with the degree and cycle properties of Theorem~\ref{thm:polynomial-extension}, and with the distinguished original vertex freely prescribed. For $s=1$ no weight condition is required.
\end{theorem}
\begin{proof}
Use the fixed two-block construction of Theorem~\ref{thm:polynomial-extension} at even order $N$. According to whether the distinguished vertex belongs to $U$, prescribe one or zero exceptional roots in the first block, and all other exceptional roots in the second (bulk) block. Both prescribed reduced classes and boundary exclusions are those of that construction. By Lemma~\ref{lem:good-exceptional-roots}, if $m\le c\sqrt N/\log N$ with sufficiently small $c$, the exceptional labels can be chosen mutually coprime with each having at most $K\sqrt N$ conflicts among all labels. The term $m^2(\log(m+2))^2$, on choosing the constant large enough, guarantees this condition throughout the indicated range of $N$; this is the same threshold estimate used in Corollary~\ref{cor:polynomial-mu}. If $m=0$, no root choices or exclusions of this kind are needed.

For $s\ge2$ apply the loss-free part of Theorem~\ref{thm:weighted-separation} to the two prescribed blocks with the feasible weights. For $s=1$ take the whole prescribed class in each block as the candidate set. In either case the supply for color $j$ is at least $c' N/(\log N)^{1-\theta_j}$, with $\theta_1=1$ when $s=1$. In particular it is always at least $c' N/\log N$. Delete all labels equal or noncoprime to one of the exceptional roots. At most $m(1+K\sqrt N)$ labels are lost in total; taking $c$ small enough makes this at most $(c'/2)N/\log N$. Consequently all ordinary color supplies retain at least half their lower-bound order. The threshold $N\ge C_{s,\eta} H_0$ then ensures at least $sn_j+8$ candidates for each ordinary color in each block by the loss-free threshold calculation in Theorem~\ref{thm:unbalanced-extension}.

Choose the nonexceptional distinguished label if needed, and choose the ordinary labels in the bulk block in order of nondecreasing class size, as in that theorem. The ordinary edges are coprime by prime separation, all pairs involving an exceptional vertex are coprime by construction, and the geometric labeling conditions of Theorem~\ref{thm:polynomial-extension} hold. The same root-corona labeling and odd-order padding now finish the proof. Increasing the threshold constant absorbs the loss of one label in the odd case.
\end{proof}

\begin{corollary}[Sharp profiles after removing very small parts]\label{cor:hybrid-multipartite}
Fix $r$. For a complete $r$-partite core, choose some of its parts whose total size $m$ satisfies $m=O(\sqrt{\mathcal H}/\log(2\mathcal H))$. Suppose that the remaining nonempty parts meet the weight condition of Theorem~\ref{thm:hybrid-extension} (or there is just one remaining part). Then its minimum host order is $\Theta(\mathcal H)$, with constants depending on the fixed parameters.
\end{corollary}
\begin{proof}
Here $H_0\le\mathcal H$ and $m^2(\log(m+2))^2=O(\mathcal H)$. Apply Theorem~\ref{thm:hybrid-extension} with $U$ the union of the removed parts. The subset-product lower bound from Theorem~\ref{thm:sharp-multipartite}, together with the order restriction, gives $\Omega_r(\mathcal H)$ as before.
\end{proof}

\section{Degeneracy-, degree- and bandwidth-dependent extension bounds}\label{nav:sec:sparse-extension}
\label{sec:bandwidth-extension}
The graph-constrained selection theorem also permits substantially smaller extensions when the original graph is sparse or has small bandwidth. 

\begin{definition}[Bandwidth]\label{def:bandwidth}
Here the bandwidth $b$ of an ordering is the maximum position difference of adjacent vertices; the bandwidth of a graph is the minimum of this quantity over all vertex orderings.
\end{definition}

\begin{theorem}[Degeneracy-sensitive induced extensions]\label{thm:degenerate-extension}
For every $\varepsilon>0$ there is a constant $C_\varepsilon$ such that every connected $D$-degenerate graph $G$ of order $n\ge2$ has a uniformly prime induced extension of every order
\[
 N\ge C_\varepsilon\left(n\log(D+2)+(D+1)^{2+\varepsilon}\right)
\]
with all the structural properties of Theorem~\ref{thm:polynomial-extension}: all cycles are preserved, every original vertex gains exactly one neighbor, all but one receive just a single leaf, and the maximum degree is $\max\{3,\Delta(G)+1\}$. The exceptional vertex may be prescribed.
\end{theorem}
\begin{proof}
For even $N$ use the fixed two-block corona construction in Theorem~\ref{thm:polynomial-extension}, choosing $L$ a power of two between $N/4$ and $N/2$. Increase $C_\varepsilon$ so that $N\ge8n$ and that both path coronas have the required lengths. For the distinguished vertex prescribe the first block and reduced class $7\bmod30$; for all others prescribe the second block and reduced class $1\bmod4$. Apply Theorem~\ref{thm:degenerate-selection} with $h=2$, $\kappa=1/4$ and boundary exclusion $b=4$. The resulting root labels satisfy precisely the conditions needed for the corona labelings of Theorem~\ref{thm:polynomial-extension}: the roots are distinct, coprime across all original edges, and in the required classes and interior positions. In the second block no two selected odd roots are in consecutive pairs, so the remaining odd labels differ successively by two or four after their pairs are deleted. The rest of that theorem's construction, including the odd-order padding using the even construction on $N-1$ vertices, applies verbatim. Enlarging the constant covers the loss of one label for odd $N$. The claimed degree and cycle properties are properties of the fixed graph construction.
\end{proof}

\begin{corollary}[Linear-order extensions for bounded degeneracy]\label{cor:degenerate-linear}
For each fixed $D$, every connected $D$-degenerate graph of order $n$ has a degree-one, cycle-preserving uniformly prime induced extension of order $O_D(n)$, and such extensions exist at every order at least $C_D n$ for an appropriate constant $C_D$. In particular:
\begin{enumerate}
\item every tree has a uniformly prime tree extension of linear order;
\item every connected simple planar graph has a planar uniformly prime extension of linear order;
\item every connected graph of bounded maximum degree has a uniformly prime extension of linear order, with no bandwidth restriction.
\end{enumerate}
\end{corollary}
\begin{proof}
For fixed $D$ the threshold in Theorem~\ref{thm:degenerate-extension} is $O_D(n)$. Trees are $1$-degenerate; simple planar graphs are $5$-degenerate by Euler's formula applied to their subgraphs; and a graph of maximum degree at most $D$ is $D$-degenerate. The host is obtained by attaching trees each meeting the original graph at exactly one vertex, so it is a tree when the original graph is a tree, and retains planarity when the original graph is planar.
\end{proof}

This improves the bounded-chromatic estimate for bounded-degeneracy classes, even when individual vertices have large degree. It also removes the bandwidth dependence of the host-order bound when only a fixed degree bound is prescribed. It does not imply that the original graph is uniformly prime, or that a sublinear number of added vertices always suffices.

\begin{theorem}[Near-quadratic degeneracy threshold]\label{thm:degenerate-near-quadratic}
Under the fixed block, residue and boundary hypotheses of Theorem~\ref{thm:degenerate-selection}, its coprime injection conclusion holds if
\[
 N\ge C\bigl(n+(D+1)^2\bigr)(\log(D+2))^2.
\]
In particular every connected $D$-degenerate graph of order $n\ge2$ has a degree-one, cycle-preserving induced uniformly prime extension of every order satisfying this inequality (with an absolute $C$), with the additional structural properties of Theorem~\ref{thm:polynomial-extension}.
\end{theorem}
\begin{proof}
If $N\ge C_1(D+1)^3$ for a sufficiently large $C_1$, the conclusion follows from Theorem~\ref{thm:degenerate-selection} with $\varepsilon=1$, by increasing $C$ to ensure also the required $n\log(D+2)$ term. Otherwise $\log N\ll\log(D+2)$ with a constant depending only on $C_1$. In this regime the CRT transfer of McNew's rough-number estimate in Theorem~\ref{thm:concentrated-coprime-roots} applies to each of the fixed number of trimmed blocks. With a common cutoff $y\asymp\sqrt N$, $N^{1/4}\le y\le\sqrt N$, it gives at least $c_0N/(\log N)^2$ rough candidates in each prescribed class. By Lemma~\ref{lem:rough-label-conflicts} their total conflict edge count is $E\ll N^{3/2}/(\log N)^3$.

Remove from the union every candidate having conflict degree greater than
\[
 T=\frac{c_0N}{4(D+1)(\log N)^2}.
\]
There are at most $2E/T=O((D+1)\sqrt N/\log N)$ such candidates. Since $\sqrt N\ge C_2(D+1)\log N$ with arbitrarily large fixed $C_2$ upon increasing $C$, this removes at most $c_0N/(2(\log N)^2)$ from any block. Process the vertices in a degeneracy ordering with at most $D$ earlier neighbors per vertex. At each step at most $n-1$ candidates have been used, and at most $DT$ conflict with earlier neighbors. The assumed bound, with $C$ increased, ensures $n\le c_0 N/(8(\log N)^2)$. The residual candidate set in the prescribed block has size at least $c_0 N/(2(\log N)^2)$, strictly more than these two exclusions. Greedy injection therefore succeeds in every interval. Finitely many small values may be absorbed in $C$.

For even host orders apply the selection result to the fixed two-block graph of Theorem~\ref{thm:polynomial-extension}, with classes $7\bmod30$ and $1\bmod4$, block proportions at least $1/4$, and boundary exclusions of four positions. Its corona labeling argument uses only these classes, distinctness and coprimality across core edges. The conclusion follows with the same structural properties; for odd orders apply that construction at order $N-1$ and its pendant padding, increasing $C$ to account for the lost position.
\end{proof}

Together with Theorem~\ref{thm:degenerate-selection}, this gives two complementary sufficient orders: $O_\varepsilon(n\log(D+2)+(D+1)^{2+\varepsilon})$ and $O((n+(D+1)^2)\log^2(D+2))$. The smaller bound can be used in each parameter range.

\begin{theorem}[Linear hosts beyond bounded degeneracy]\label{thm:two-scale-host}
Let a connected graph $G$ of order $n\ge2$ have a set $U$ of $m$ vertices with $G-U$ $D$-degenerate, $G[U]$ $d$-degenerate, and $|N_G(v)\cap U|\le B$ for every $v\notin U$. There is an absolute constant $C$ such that every order
\[
 N\ge C\left(n\log(D+2)+(D+1)^3+
 (m+(d+1)^2)\log^2(2n)+(B+1)^2\right)
\]
admits a uniformly prime induced extension with the degree and cycle properties of Theorem~\ref{thm:polynomial-extension}, including a freely prescribed distinguished vertex. In particular, if $D$ is bounded, $m=O(n/\log^2(2n))$, $d=O(\sqrt n/\log(2n))$ and $B=O(\sqrt n)$, the host order is $O(n)$.
\end{theorem}
\begin{proof}
For even $N$ use the two-block corona construction of Theorem~\ref{thm:polynomial-extension}. Apply Theorem~\ref{thm:two-scale-selection} with its two blocks, their length proportions at least $1/4$, classes $7\bmod30$ and $1\bmod4$, and four-position boundary exclusions. Prescribe the distinguished vertex in the first block irrespective of whether it lies in $U$, and all others in the second. This gives all required coprime core labels; the pair deletion, corona labelings and joining edge of the earlier construction depend only on the two reduced classes and interior positions. The stated order and degree conclusions follow unchanged. For odd $N$ apply the construction at $N-1$ and the same pendant padding, increasing the constant for the loss of one position.
\end{proof}

For example, let $m=\lfloor \sqrt n\rfloor$ and take the join of a path on $n-m$ vertices and an arbitrary $d$-degenerate graph on $m$ vertices with $d=O(\sqrt n/\log(2n))$. Use the latter graph as $G[U]$. Then $D\le1$, $B=m$ and Theorem~\ref{thm:two-scale-host} gives linear order. In particular, one can take $G[U]$ to have a clique of order $\lfloor \sqrt n/\log(2n)\rfloor$ and all remaining vertices isolated. These connected cores have unbounded chromatic number and degeneracy, so neither bounded-degeneracy nor fixed-chromatic host estimates suffice to obtain this linear conclusion. The vertex-cover bound alone is also insufficient: a matching of size $\lfloor(n-m)/2\rfloor$ in the path forces every vertex cover to have linear size. The distinction is the separate treatment of the small but potentially dense part.

\subsection{Core-profile selection and linear induced hosts}
For a finite graph $G$, let $C_k(G)$ be its $k$-core (see~\cite{BatageljZaversnik2003}), the largest induced subgraph of minimum degree at least $k$ (allowing the empty graph), and put $n_k=|V(C_k(G))|$. Such a largest subgraph exists by taking the union of the vertex sets of all induced subgraphs of minimum degree at least $k$. Write $D$ for the degeneracy of $G$ and $k(v)$ for the largest $k$ with $v\in V(C_k(G))$. In particular $C_0(G)=G$. Define the core profile parameter
\[
 Q(G)=\max_{0\le k\le D} n_k(\log(k+2))^2.
\]
Unlike the maximum core number, this records how many vertices actually need a higher roughness threshold.

\begin{lemma}[Simultaneous roughness pruning]\label{lem:simultaneous-roughness}
For an interval $I$ of $N$ consecutive positive integers define
\[
 W_N(x)=\sum_{\substack{p\mid x\\p<N,\ p\text{ prime}}}\frac{w_N(p)}p,
 \qquad
 w_N(p)=\begin{cases}1,&p\le N^{3/4},\\\log(2N),&p>N^{3/4}.\end{cases}
\]
For $2\le y,z\le\sqrt N$, the number of $y$-rough labels of $I\setminus\{x\}$ not coprime to $x$ is at most $C_0 NW_N(x)/\log(2y)$, and
\[
 \sum_{\substack{x\in I\\x\text{ is }z\text{-rough}}}W_N(x)
 \ll\frac{N}{z(\log(2z))^2}.
\]
The constants are absolute, independent of the start of $I$ and both cutoffs.
\end{lemma}
\begin{proof}
A prime common to two distinct labels is smaller than $N$. For $y<p\le N^{3/4}$, the quotient-sieve estimate in the proof of Lemma~\ref{lem:rough-label-conflicts} bounds the number of $y$-rough multiples by $O(N/(p\log(2y)))$. Indeed the quotient interval has length $M_p=N/p+O(1)$ and sieving at $\min(y,M_p^\delta)$ for fixed $0<\delta<1/4$ gives a logarithm comparable to $\log(2y)$. For larger $p<N$ there are at most $2N/p$ multiples. Summation over primes dividing $x$ proves the first assertion. The same quotient bound at cutoff $z$, and the trivial bound at larger primes, give
\[
 \sum_{x\text{ is }z\text{-rough}} W_N(x)
 \ll\frac{N}{\log(2z)}\sum_{p>z}p^{-2}
 +N\log(2N)\sum_{p>N^{3/4}}p^{-2}
 \ll\frac{N}{z(\log(2z))^2}+N^{1/4}.
\]
Here $\sum_{p>t}p^{-2}\ll1/(t\log(2t))$ as in Lemma~\ref{lem:rough-label-conflicts}. The final term is absorbed uniformly for $z\le\sqrt N$. This also covers the label $1$, for which the sum is empty.
\end{proof}

\begin{theorem}[Core-profile coprime selection]\label{thm:core-profile-selection}
Under the fixed block, reduced-class and boundary hypotheses of Theorem~\ref{thm:degenerate-selection}, the same coprime injection conclusion holds for every graph of order $n\ge1$ and degeneracy $D$ if
\[
 N\ge C\bigl(Q(G)+(D+1)^2(\log(D+2))^2\bigr),
\]
where $C$ depends only on the fixed block parameters.
\end{theorem}
\begin{proof}
Put $L=\log(2N)$ and $Y=(\kappa N/2)^{1/3}$. Increase $C$ so the trimmed blocks have length at least $\kappa N/2$ and $N$ is sufficiently large. For every real $2\le y\le Y$, the linear sieve of Lemma~\ref{lem:interval-linear-sieve}, with margin $1/6$, gives at least $c_0N/\log(2y)$ labels of roughness $y$ in each required trimmed block and class. Remove from the $y$-rough labels of the whole interval those with $W_N(x)>K/(y\log(2y))$. By Lemma~\ref{lem:simultaneous-roughness} at most $O(N/(K\log(2y)))$ are removed. Thus, at every such cutoff, at least $c_0N/(2\log(2y))$ candidates per block remain if $K$ is a sufficiently large fixed constant.

For the high-roughness pool use the CRT transfer of McNew's estimate in Theorem~\ref{thm:concentrated-coprime-roots} (or Corollary~\ref{cor:multi-distinguished-roots}). A common cutoff $z\asymp\sqrt N$, $z\le\sqrt N$, supplies at least $c_1N/L^2$ candidates of roughness $z$ in each prescribed trimmed block and class. Discard labels with $W_N(x)>K/z$. The second assertion of Lemma~\ref{lem:simultaneous-roughness} bounds the number removed by $O(N/(KL^2))$. Increase $K$ once, independently of all low cutoffs, to leave at least $c_1N/(2L^2)$ in each block. We may assume $z\ge Y$. Crucially, the single weight controls conflicts with candidates at all cutoffs; no additional losses are needed for multiple pools.

There is an ordering in nonincreasing $k(v)$ for which each vertex $v$ has at most $k(v)$ earlier neighbors. To see this, delete vertices of $C_k(G)\setminus C_{k+1}(G)$ in increasing order of $k$, choosing at each step a vertex of current degree at most $k$. If no such vertex were available while the difference was nonempty, the remaining graph would have minimum degree at least $k+1$, since vertices in $C_{k+1}(G)$ already have this many neighbors there. This contradicts maximality of the $(k+1)$-core. Reverse the deletion order.

Fix a large constant $A\ge2$. At a vertex of core number $k$ use the low pool with $y_k=A(k+1)$ if $y_k\le Y$, and otherwise the high pool with cutoff $z$. Process vertices in the ordering just proved. At a low-pool step every earlier label has weight at most $K/y_k$: earlier low cutoffs are at least $y_k$ and earlier high labels have weight at most $K/z$. At most $k$ earlier neighbors can therefore exclude at most
\[
 C_0 KkN/(y_k\log(2y_k))\le C_0KN/(A\log(2y_k))
\]
candidates, by the first assertion of Lemma~\ref{lem:simultaneous-roughness}. Choose $A$ so that this is at most $c_0N/(8\log(2y_k))$. The number of earlier labels is at most $n_k$, and $n_k\log(2y_k)\ll_A Q(G)$. Hence increasing $C$ makes the used labels exclude at most another $c_0N/(8\log(2y_k))$. This is strictly fewer than the retained candidates.

At a high-pool step all earlier vertices also use the high pool, so at most $D$ earlier neighbors exclude at most $C_0KD N/(z\log(2z))\ll D\sqrt N/L$ labels. The assumed quadratic-logarithmic term makes this at most $c_1N/(8L^2)$: the function $\log(2N)/\sqrt N$ is eventually decreasing, and on $N\ge C(D+1)^2\log^2(D+2)$ its product with $D$ is uniformly $O((1+\log C)/\sqrt C)$. Also $A(k+1)>Y$ implies $\log(k+2)\gg L$ for sufficiently large $N$ (depending on fixed $A,\kappa$). Thus $n_k\ll Q(G)/L^2$, and increasing $C$ makes the used labels exclude at most $c_1N/(8L^2)$. At either type of step a candidate remains. The later endpoint of each edge is chosen coprime to its earlier endpoint, and all labels are distinct. All constants were chosen independently of the interval start.
\end{proof}

\begin{corollary}[Core-profile induced hosts]\label{cor:core-profile-host}
Every connected graph $G$ of order $n\ge2$ has a uniformly prime induced extension of every order
\[
 N\ge C\bigl(Q(G)+(D+1)^2(\log(D+2))^2\bigr)
\]
with the degree, cycle and distinguished-vertex properties of Theorem~\ref{thm:polynomial-extension}. The constant is absolute. In particular a sufficient host order is
\[
 O\bigl(n+|E(G)|+(D+1)^2(\log(D+2))^2\bigr).
\]
Linear-order extensions exist whenever $n_k=O(n/(\log(k+2))^2)$ uniformly in $k$ and $D=O(\sqrt n/\log(2n))$. The latter conclusion includes bounded-average-degree graphs satisfying this degeneracy bound, without any maximum-degree restriction.
\end{corollary}
\begin{proof}
Use Theorem~\ref{thm:core-profile-selection} with the fixed two blocks, boundary exclusions and classes $7\bmod30$ and $1\bmod4$ of Theorem~\ref{thm:polynomial-extension}. Increasing $C$ ensures $N\ge8n+16$, so both path coronas have the required lengths. For even $N$ the same corona construction applies, since it depends only on the residue classes, interior positions and coprimality on the core edges. For odd $N$ apply the even construction at $N-1$ and its pendant padding, increasing $C$. For $k\ge1$, the minimum-degree property of $C_k(G)$ gives $kn_k\le2|E(G)|$. Since $\sup_{k\ge1}(\log(k+2))^2/k<\infty$ and $n_0=n$, we have $Q(G)\ll n+|E(G)|$. The remaining conclusions follow from the sufficient order.
\end{proof}

The core-profile bound replaces the term $n\log^2(D+2)$ of Theorem~\ref{thm:degenerate-near-quadratic} by a possibly much smaller parameter. Its linear-order criterion is not restricted to bounded average degree or to the small exceptional set in Theorem~\ref{thm:two-scale-host}. For example, let $J$ tend to infinity, put $M=2^{4J}$, and for each $1\le j\le J$ take $\lfloor M/(j^3 2^j)\rfloor$ disjoint cliques of order $2^j$. Join all cliques in a chain by bridge edges between one chosen vertex of each clique. The order $n$ is $\Theta(M)$ and $D\le2^J+1$, so the quadratic-logarithmic term is $o(n)$. A vertex of core number at least $k\ge4$ has degree at least $k$, and hence lies in a clique with $2^j\ge k-1$. The sum of the sizes of these groups is $O(M/(\log(k+2))^2)$ by the tail estimate for $\sum j^{-3}$; bounded $k$ are immediate. Thus $Q(G)=O(n)$ and linear-order induced extensions exist. The top group alone contributes $\gg M2^J/J^3$ edges, so the average degree is unbounded. For any fixed $D_0$, choose a fixed $j$ with $2^j\ge2(D_0+1)$: any deletion leaving a $D_0$-degenerate induced subgraph must delete at least half the vertices of each clique in that group. This costs $\Omega_{D_0}(n)$ vertices, ruling out the linear-order sufficient criterion of Theorem~\ref{thm:two-scale-host} for this example. The core-profile method therefore handles a different range of graphs, including connected graphs with unbounded average degree and chromatic number.

\begin{theorem}[Quantitative sparse-graph extension]\label{thm:sparse-extension}
Fix $0<\varepsilon<1$. For any connected graph $G$ of order $n\ge2$, maximum degree $\Delta$, and bandwidth $b$, put $D_0=\Delta+1$. There is a constant $C_\varepsilon$ depending only on $\varepsilon$ such that $G$ admits a degree-one, cycle-preserving uniformly prime extension of every order at least
\[
 C_\varepsilon n\left(D_0^{2+\varepsilon}
 +D_0\log(b+2)\log\bigl(2+D_0\log(b+2)\bigr)\right).
\]
Every original vertex gains exactly one neighbor, and the maximum degree of the extension is $\max\{3,\Delta+1\}$.
\end{theorem}
\begin{proof}
Choose an ordering realizing bandwidth $b$. Let $L$ be an even integer above the threshold in Theorem~\ref{thm:graph-block-selection}, chosen within twice that threshold after enlarging the constant, and set $q=L/2$. Attach a copy of $(\mathcal C_q,w_{q-1})$ at each original vertex as in Theorem~\ref{thm:degree-one-extension}. Partition an arbitrary interval of $nL$ integers into blocks of length $L$. Apply Theorem~\ref{thm:graph-block-selection} with $h=4$, $r=7$ and $d=30$ to choose representatives that are coprime across the original edges. These satisfy the hypotheses of Lemma~\ref{lem:odd-leaf-root}, so each rooted corona is labeled with its representative at the root. All edges in the original graph and the attached trees are coprime. Thus the connected degree-one extension is uniformly prime, and the cycles and maximum degree have the asserted properties.

For any greater order, attach a path of the necessary length at the first backbone endpoint of the first block's rooted corona. Label the original construction using the final $nL$ integers and the new path using consecutive earlier labels, as in Theorem~\ref{thm:cycle-preserving}. The first backbone endpoint receives the smallest odd integer of the final interval; the boundary edge is consecutive or has odd endpoints with difference two. That endpoint originally has degree two, so the added path does not raise the maximum auxiliary degree above three. The structural assertions are preserved.
\end{proof}

\begin{corollary}[Bounded-size local attachments for bounded bandwidth]\label{cor:bounded-degree-linear}
Fix a bandwidth bound $b$. There is an even integer $L_b$ depending only on $b$ such that for every connected graph $G$ of order $n\ge2$ and bandwidth at most $b$, attaching a copy of $(\mathcal C_{L_b/2},w_{L_b/2-1})$ at every original vertex produces a uniformly prime graph of order $L_bn$, with degree increase exactly one and no new cycles.
\end{corollary}
\begin{proof}
Every graph of bandwidth at most $b$ has maximum degree at most $2b$. Consequently the required block length in Theorem~\ref{thm:graph-block-selection} is bounded solely in terms of $b$. Choose a sufficiently large even $L_b$ and apply the first part of the proof of Theorem~\ref{thm:sparse-extension}, without padding. This gives the stated local attachment at every vertex.
\end{proof}

In contrast to Theorem~\ref{thm:degenerate-extension}, this construction uses a uniformly bounded-size rooted tree at each original vertex. For general bounded-degree graphs the earlier chromatic bound $O_D(n(\log(2n))^{D/(D+1)})$ and the degree-and-bandwidth estimate are both superseded for host order by the linear bound of Corollary~\ref{cor:degenerate-linear}, but the one-block-per-vertex construction has a different attachment structure.

\begin{corollary}[A complementary degree-dependent bound]\label{cor:square-root-sparse-extension}
The degree-one, cycle-preserving extension in Theorem~\ref{thm:sparse-extension} also exists at every order at least
\[
 Cn\left(D_0^2(\log(2D_0))^2+
        D_0\log(b+2)\bigl(\log(2+D_0\log(b+2))\bigr)^3\right)
\]
for an absolute constant $C$. Thus one may take the smaller of the two sufficient bounds, retaining the earlier bandwidth-dependent bound and replacing the polynomial degree term by a quadratic term with logarithmic factors when it is advantageous.
\end{corollary}
\begin{proof}
Apply Theorem~\ref{thm:graph-block-square-root} with the same reduced class $7\bmod30$, boundary exclusion four, and bandwidth ordering as in Theorem~\ref{thm:sparse-extension}. Choose the block length even, within twice the sufficient threshold after enlargement of the constant. The rooted corona construction, its degree and cycle properties, and the path padding for all larger orders are identical to that theorem.
\end{proof}

\section{Fractional-color and graph-template extension bounds}\label{sec:fractional-extensions}

We now use the independent-set allocations of Section~\ref{sec:fractional-prime-separation} to obtain host-order scales that distinguish graphs with the same ordinary chromatic number. Let $F$ be a fixed connected graph of order $r\ge2$. Write $n=\sum_j n_j$, $L=\log(2n)$, and define
\[
 \mathcal H_F(\mathbf n)=
 \max\left\{n,\ \max_{\substack{w_j\ge0\\\sum_jw_j=1}}
 \left(\prod_{j=1}^r n_j^{w_j}\right)L^{1-a_F(w)}\right\}.
\]
The inner maximum exists by continuity on the weight simplex. We take all $n_j$ positive.

\begin{theorem}[Induced extensions for fixed graph templates]\label{thm:fractional-host}
Let $G$ be a connected graph on $n$ vertices admitting a homomorphism to $F$ with fiber sizes $\mathbf n$. Then $G$ has a uniformly prime induced extension of every order
\[
 N\ge C_F\mathcal H_F(\mathbf n)\exp(C_F\Lambda(n)),
\]
with all the structural properties of Theorem~\ref{thm:polynomial-extension}: every original vertex gains exactly one neighbor, all but one receive only a leaf, the exceptional vertex can be prescribed, no new cycle is created and the maximum degree is $\max\{3,\Delta(G)+1\}$.

If for some fixed $\eta>0$ the feasible marginals of Lemma~\ref{lem:fractional-profile} with $H=\mathcal H_F(\mathbf n)$ can be chosen with $\{j:\theta_j<\eta\}$ independent in $F$, the sufficient bound is $N\ge C_{F,\eta}\mathcal H_F(\mathbf n)$ without the loss.

Conversely, for the full blow-up $F(\mathbf n)$, one has
\[
 \mathcal H_F(\mathbf n)\ll_F
 \rho_{\rm int}(F(\mathbf n))\le h(F(\mathbf n)).
\]
Thus the order estimate is sharp up to $\exp(O_F(\Lambda(n)))$ for every full blow-up, and up to constants under the loss-free hypothesis.
\end{theorem}
\begin{proof}
For the upper bound, Lemma~\ref{lem:fractional-profile} supplies a feasible marginal vector $\theta$ with $H=\mathcal H_F(\mathbf n)$. For an even prescribed host order, use the two-block construction of Theorem~\ref{thm:polynomial-extension}. In its first block take the reduced class $7\bmod30$ and in the second the class $1\bmod4$, with the fixed boundary exclusions in that proof. Both blocks have lengths at least a fixed positive fraction of $N$. Apply Theorem~\ref{thm:fractional-separation} simultaneously in these blocks. The supply in each block for type $j$ is at least
\[
 c_F N(\log N)^{-(1-\theta_j)}\exp(-C_F\Lambda(N)).
\]
Since $n\le H\le nL$, at $N_0=A H\exp(B\Lambda(n))$ with fixed $A,B$, we have $\log N_0\le2L$ and $\Lambda(N_0)\le2\Lambda(n)$ for large $n$. The feasibility inequality gives a supply at least $(c_F/2)A n_j e^{(B-2C_F)\Lambda(n)}$ there. Choose $B>2C_F$ and $A$ sufficiently large so the supply exceeds $rn_j+8$ for each type. The bound remains true at all greater orders by eventual monotonicity of $N(\log N)^{-\beta}e^{-C_F\Lambda(N)}$, uniformly for $0\le\beta\le1$, as shown in the proof of Theorem~\ref{thm:unbalanced-extension}. In the loss-free case the stronger supply from Theorem~\ref{thm:fractional-separation} gives the same calculation at $N_0=AH$ without the exponential factor. Enlarge constants to ensure $N\ge8n$, to accommodate small orders, the boundary exclusions and the one fewer label needed in odd-order padding.

Give the distinguished original vertex an eligible label in the first block. In the second block process the types in nondecreasing order of the $n_j$, choosing distinct eligible labels for the remaining original vertices. At most $(r-1)n_j$ labels are already used when type $j$ is processed, so the supply suffices even when nonadjacent types have overlapping eligible pools. Edges of $G$ map to edges of $F$; hence their labels are coprime by the independent-set condition. All residue and boundary hypotheses of the rooted-corona completion in Theorem~\ref{thm:polynomial-extension} are satisfied, and its fixed graph and odd-order padding remain valid. The structural properties are therefore preserved.

For the lower bound let any interval of length $N$ admit a coprime injection of the full blow-up. Its fiber label sets satisfy Proposition~\ref{prop:fractional-blowup-obstruction}, and $N\ge n$. Consequently, for every normalized weight vector $w$,
\[
 N\gg_F \prod_j n_j^{w_j}(\log(2N))^{1-a_F(w)}
 \ge \prod_j n_j^{w_j}L^{1-a_F(w)}
\]
with a common implied constant (also in the last comparison). Taking the maximum, including $n$, proves the lower bound for the interval threshold, hence for the host.
\end{proof}

The balanced case has a particularly simple exact logarithmic scale. Recall the fractional chromatic number $\chi_f(F)$, defined by the linear program of assigning nonnegative weights to independent sets so that the weights covering each vertex total at least one and the sum of all weights is minimized (see~\cite{ScheinermanUllman1997}). Equivalently, by linear programming duality,
\[
 \frac1{\chi_f(F)}
 =\min_{\substack{w\ge0\\\sum_jw_j=1}}a_F(w).
\]
Indeed the dual maximizes the sum of nonnegative vertex weights subject to maximum independent-set weight at most one. Normalizing a dual optimizer and conversely rescaling a normalized vector by $1/a_F(w)$ proves this formula. Normalizing an optimal fractional coloring to a probability distribution gives marginals all at least $1/\chi_f(F)$.

\begin{corollary}[Sharp fractional chromatic scale]\label{cor:fractional-balanced-host}
Let $F$ be fixed, connected, and have at least one edge. Write $F[m]=F(m,\ldots,m)$. Then
\[
 \rho_{\rm int}(F[m])\asymp_F h(F[m])
 \asymp_F m(\log(2m))^{1-1/\chi_f(F)}.
\]
Moreover, every connected $n$-vertex graph admitting a homomorphism to $F$ has a degree-one, cycle-preserving uniformly prime induced extension at every order at least
\[
 C_F n(\log(2n))^{1-1/\chi_f(F)}.
\]
For the full balanced blow-up the same order of growth holds for $\mu(F[m])$. Equivalently, uniformly over all intervals $I$ of length $N$, the largest $m$ such that the interval coprimality graph contains $F[m]$ as a subgraph has order
\[
 \Theta_F\left(\frac{N}{(\log(2N))^{1-1/\chi_f(F)}}\right).
\]
\end{corollary}
\begin{proof}
The obstruction with an optimal normalized dual weight gives the lower bound in the balanced case. For both upper bounds use the marginal vector from the normalized fractional coloring. Each marginal is at least the fixed positive constant $1/\chi_f(F)$, so the loss-free separation theorem applies. For a balanced blow-up the required size in each type is $m$ and for a homomorphic core it is at most $n$; the supply and two-block completion of the preceding theorem thus give the displayed bounds. Empty types in the latter assertion cause no difficulty, since they require no labels. The original order of a balanced blow-up is $rm$; because $\chi_f(F)\ge2$, the host order divided by $rm$ tends to infinity. Subtracting $rm$ does not change its order of growth. For the interval capacity, use Proposition~\ref{prop:fractional-blowup-obstruction} for the upper bound. For the lower bound take $m$ to be the integer part of a sufficiently small positive constant times $N/(\log(2N))^{1-1/\chi_f(F)}$ and use the uniform host upper bound (or the simultaneous supply directly).
\end{proof}

For example, if $F=C_{2k+1}$ with fixed $k\ge2$, its independent sets have size at most $k$, so the uniform weight vector gives $a_F(w)=k/(2k+1)$. Rotating a maximum independent set through the cycle gives a probability distribution with every marginal equal to $k/(2k+1)$. These two witnesses certify $\chi_f(F)=(2k+1)/k$, and hence
\[
 h(C_{2k+1}[m])\asymp_k m(\log(2m))^{(k+1)/(2k+1)}.
\]
In particular the exponent for $C_5[m]$ is $3/5$, strictly below the exponent $2/3$ from the ordinary three-color bound. For $F=K_r$, this recovers the exponent $1-1/r$ of Corollary~\ref{cor:sharp-colored-augmentation}. The theorem asserts the sharp logarithmic scale for fixed templates, not the leading multiplicative constant, and the implied constants need not be uniform over growing template graphs.

\begin{corollary}[Edge-sensitive profiles for bipartite templates]\label{cor:fractional-bipartite-profile}
If $F$ is fixed, connected and bipartite with at least one edge, then
\[
 \mathcal H_F(\mathbf n)
 =\max\left\{n,\max_{ij\in E(F)}\sqrt{n_i n_j\log(2n)}\right\}.
\]
Consequently the host order of its full blow-up lies between constant multiples of this scale and the scale times $\exp(O_F(\Lambda(n)))$, with no loss whenever the marginal hypothesis of Theorem~\ref{thm:fractional-host} holds. In particular, let the four vertices of $P_4$ have sizes $m,\ell,\ell,m$ in path order, where
\[
 \ell=\left\lfloor\frac{m}{(\log(2m))^a}\right\rfloor,
 \qquad 0<a<1
\]
and $a$ is fixed. Then
\[
 h(P_4(m,\ell,\ell,m))\asymp_a
 m(\log(2m))^{(1-a)/2}.
\]
\end{corollary}
\begin{proof}
For a bipartition $U,W$ of $F$, the stable-set polytope is exactly the set of $\theta\in[0,1]^r$ with $\theta_i+\theta_j\le1$ for every edge. Necessity is immediate. For sufficiency choose $u$ uniformly in $[0,1]$, include $i\in U$ when $u<\theta_i$, and include $j\in W$ when $u>1-\theta_j$. No edge has both endpoints included, while the marginal probabilities are precisely $\theta$. By Lemma~\ref{lem:fractional-profile}, $\mathcal H_F$ is the least $H\ge n$ with the vector of lower marginals $t_j=\max(0,1-\log(H/n_j)/\log L)$ in that polytope. The edge constraints are equivalent to $n_i n_j L\le H^2$: when both lower marginals are positive this is obtained directly by addition, and when one is zero the marginal inequality follows from $H\ge n$ and the product inequality also holds since one size is at most $H/L$. This proves the formula and the general consequences.

In the example, $n=2(m+\ell)$ and $L=\log(2n)=\log(2m)+O(1)$. The largest edge product is $m\ell$, so $\mathcal H_{P_4}\asymp_a mL^{(1-a)/2}$. For all sufficiently large $m$ the lower marginals at this value of $H=\mathcal H_{P_4}$ tend to $(1+a)/2,(1-a)/2,(1-a)/2,(1+a)/2$, respectively. They are feasible by the preceding formula and all are bounded below by $(1-a)/4>0$. Thus the loss-free bound applies, and the product obstruction supplies the lower bound. The two ordinary bipartition sizes are both $m+\ell$, so the bound using only those two sizes would instead have order $m\sqrt{\log(2m)}$.
\end{proof}

\section{A smaller loss for arbitrary template profiles}\label{sec:scale478}

The bounds above leave a gap when adjacent types both have small
marginals. We reduce it by requiring one prime group in each of
several bands of increasing sizes. A quotient sieve sees only part
of this pattern. The choices in the invisible bands pay for the
number of scales at which this happens.

\begin{theorem}[Separation with type-dependent bands]\label{thm:scale478}
Under the hypotheses of Theorem~\ref{thm:fractional-separation},
write $R(x)=1+\log U(x)$, with $U$ as in
Theorem~\ref{thm:pattern-averaged-separation} and its preceding
definition. For some constants $c,C>0$ depending only on the fixed
template and block parameters, the simultaneous supply for each
type $j$ in each block can be taken to be at least
\[
 cN(\log N)^{-(1-\theta_j)}R(N)^{-C}.
\]
This holds for all sufficiently large $N$, uniformly in the
marginals and in the interval start.
\end{theorem}
\begin{proof}
Write $L=\log N$, $U=\log L$ locally, and let $r$ be the number
of types. Set $P_0=1$, $a_1=2$, $P_i=P_{i-1}a_i$ and
$a_{i+1}=P_i$ for $i\ge1$. Thus $P_i=2^{2^{i-1}}$ for $i\ge1$.
Stop at the first $k$ with $P_k\ge U/(100r)$. In particular
$k=O(\log\log U)$, and for large $N$,
\[
 \sum_{i=1}^j a_i\le3a_j,\qquad
 H=r\sum_{i=1}^k a_i\le 3U/100 .
\]
The sum bound follows from $a_1=a_2=2$ and subsequent doubling
or faster growth. Put $v=k^2$, $Y=N^{1/v}$,
$Z_s=Y^{2^{-s}}$ for $0\le s\le H$. Then
$\log Z_H=L2^{-H}/v\ge L^{9/10}$ eventually.
Group $s$ consists of the primes in $(Z_s,Z_{s-1}]$.
Number the bands downwards from $Y$, giving band $i$ exactly
$r a_i$ successive groups. Partition them into $r$ disjoint lists
of $a_i$ groups, one list for each type. By Lemma~\ref{lem:mertens-ratio}
each group has inverse sieve product $2+O(1/\log Z_H)$.

First assign independent sets to all odd primes up to $Y$ by the
discrepancy rule of Theorem~\ref{thm:fractional-separation}.
For type $j$ write $\theta=\theta_j$. Its depth $d$ is the largest
$i\le k$ with $\theta a_i\le1$, or zero if none exists. Put
$h_d=r\sum_{i\le d}a_i$. Then
\[
 \theta h_d\le3r,\qquad
 \min(U,1/\theta)\ll_r P_d
\]
with the usual infinity convention. Indeed if $0<d<k$ then
$1/\theta<a_{d+1}=P_d$, and the end cases follow directly.

Process types in nonincreasing order of depth. A pattern for the
current type selects one group from its own list in each of the
first $d$ bands. There are $P_d$ patterns, including the empty
pattern at depth zero. In a prescribed block and class take labels
eligible under the current assignment up to $Z_{h_d}$, divisible by
a prime from each selected group, and divisible by no prime from
any other group in the first $d$ bands. These pools are disjoint
over patterns for this type. After choosing one pattern, overwrite
its groups by the singleton $\{j\}$. All its pool members are now
eligible up to $Y$. Later overwrites are in other lists within these
same first $d$ bands and therefore do not affect the chosen pool.

Fix a block with progression length $M\asymp N$ and fixed modulus
$m$. Let $V(z)$ be the sieve product up to $z\le Y$ omitting
primes dividing $m$, forbidding primes disallowing $j$ up to
$Z_{h_d}$ and all primes above that boundary. Discrepancy and
Mertens' estimate give
\[
 V(Y)\gg_F e^{-O_F(k)}(\log Y)^{-(1-\theta)}.
\]
Indeed forbidding the first $d$ bands costs at most
$\theta h_d\log 2+O_F(1)$ in logarithmic product relative to the
initial assignment. Earlier overwrites affect at most $rk$ groups,
each of bounded reciprocal mass. Let $\mathcal A$ be the odd primes up to $Y$ not dividing $m$
that are allowed in the definition of $V$, before the selected
groups are opened. For $1\le z\le Y$, the original assignment
allows reciprocal mass $\theta\log(\log Y/\log(2z))+O_F(1)$ in
$(z,Y]$, with fixed modulus factors absorbed in the constant.
On each previously overwritten group, including a partial group,
the originally allowed mass is $O_F(\theta+1/Z_H)$ by the interval
discrepancy of Lemma~\ref{lem:prime-discrepancy} summed over
categories containing $j$. Since $rk/Z_H=o(1)$, we obtain
\[
 \sum_{\substack{z<p\le Y\\p\in\mathcal A}}\frac1p
 \ge \theta\log\frac{\log Y}{\log(2z)}-O_F(1+k\theta).
\]
Bounding the inverse product first by the full product and then
subtracting this allowed mass from its logarithm gives
\[
 \frac{V(z)}{V(Y)}
 \ll_F \frac{\log Y}{\log(2z)}
 \min\left\{1,\ e^{C_F k\theta}
       \left(\frac{\log(2z)}{\log Y}\right)^\theta\right\}.
 \tag{19.A}\label{eq:ratio478}
\]

Each exact pool has size $\asymp M V(Y)$ uniformly. To see this,
use inclusion--exclusion as in~\eqref{eq:pattern-averaged-base}.
The main multiplier is the product over the selected groups of
their inverse sieve products minus one, each factor being
$1+O(1/\log Z_H)$. The relative errors are
$O(4^k e^{-v/2}+2^k M^{-1/4}\log Y)=o(1)$ by
Lemma~\ref{lem:level-dependent-sieve} and $V(Y)\gg1/\log Y$.

We bound the average number of prime divisors in $(Y,N)$ per
pool member, averaged uniformly over patterns. For such a prime $p$
the quotients of progression members divisible by $p$ form a
progression of length $M_p=M/p+O(1)$ with the same difference $m$.
Ignore empty progressions and set $z=M_p^{1/v}$. The quotient
preserves divisibility by all primes up to $Y$.
Let $D(z)$ count the possible restrictions of the patterns to
groups in the first $d$ bands lying wholly below or at $z$.
If $t_i$ groups on the type's list in band $i$ are wholly
visible, the visible selections give $t_i$ choices and all
invisible selections give just one further choice when $t_i<a_i$.
Independence of the choices across bands gives
\[
 D(z)=\prod_{i=1}^d\bigl(t_i+\mathbf 1_{\{t_i<a_i\}}\bigr),
\]
with empty product one. For each restriction $\tau$, let $B_\tau$
be the quotient pool imposing only the background conditions up to
$z$ and the exact tests on wholly visible groups.
Then $|B_\tau|\ll M_pV(z)$.
Indeed we may ignore the one group cut by $z$ at bounded product
cost. With complete groups present, the preceding inclusion--exclusion
estimate applies since $M_p\ge Z_H^v$, with the same vanishing
relative error bound using $M_p$ in place of $M$. With none,
use the uniform sieve upper bound, or the trivial count for $z<2$.
Write $A_S$ for the original pool of pattern $S$ and
$Q_{S,p}=\{x/p:x\in A_S,\ p\mid x\}$. Division by $p$ is injective,
so disjointness of the $A_S$ gives
\[
 \sum_S |Q_{S,p}|=\left|\bigcup_S Q_{S,p}\right|
 \le\sum_\tau |B_\tau|\ll D(z)M_pV(z).
\]
In particular, each relaxed pool is charged only once even if
several patterns have identical restrictions. Dividing by the
number of patterns and using $|A_S|\asymp MV(Y)$, the mean
contribution from $p$ is
\[
 \ll \frac1p\,\frac{V(z)}{V(Y)}\,\frac{D(z)}{P_d}.
\]
Here $M_p\ll N/p$ for nonempty progressions. For $p\le\sqrt N$,
the ratio of products is bounded and $D(z)\le P_d$, giving a
total $O(1+\log v)$.

For $p>\sqrt N$ sort primes by the integer
$b=\lfloor\log_2(L/(1+\log(N/p)))\rfloor$. For large $N$,
$0\le b\le\log_2 L$. In each bin the reciprocal sum is
$O(2^{-b})$ by partial summation using $\pi(t)\ll t/\log t$:
the logarithmic width is at most $L2^{-b}$ and the endpoint
term is $O(1/L)$. Uniformly in that bin,
\[
 2^{-b}\ll \frac{\log(2z)}{\log Y}\ll v2^{-b}.
\]
This follows from $\log(2M_p)\asymp1+\log(N/p)$.
Thus the first factor $\log Y/\log(2z)$ in~\eqref{eq:ratio478}
costs only a constant after summing within a bin.

If $z$ lies in band $i\le d$, the first $i-1$ bands are
invisible, so $D(z)/P_d\le1/P_{i-1}$. The same bound holds
at the upper boundary by counting all choices in band $i$.
Here $\log M_p=v\log z\ge v\log Z_H\to\infty$, so
$M_p=M/p+O(1)$ and $M\asymp N$ give
$\log M_p=\log(N/p)+O(1)$. Hence
\[
 b=\log_2\frac{L}{\log M_p}+O(1)
   =\log_2\frac{\log Y}{\log z}+O(1).
\]
The last logarithm ranges between $h_{i-1}$ and $h_i$ in band
$i$, an interval of length $ra_i$. Thus only $O_r(a_i+1)$ bins
meet this band.
Summing these contributions costs
$O_r(\sum_{i\le d}a_i/P_{i-1})=O_r(k)$.
For $z\le Z_{h_d}$ there is just one restriction. By the second
factor of~\eqref{eq:ratio478} these bins cost at most
\[
 \frac{O_F(1)}{P_d}
 \sum_{0\le b\le\log_2 L}
 \min\{1,\exp(\theta(C'_F k-b\log 2))\}
 \ll_F \frac{k+\min(U,1/\theta)}{P_d}=O_F(k).
\]
Here $\log v=O(k)$, and after $O_F(k)$ bins the sum has a
geometric tail for $\theta>0$. At zero use the number of bins.
This proves the required $O_F(k)$ mean, also at depth zero.

Sum the means over the fixed number of blocks and choose a pattern
no worse than the average. Repeat in depth order. Finally assign
each prime above $Y$ and below $N$ independently to a uniformly
random singleton. Jensen's inequality gives expected surviving
supply at least $e^{-O_F(k)}NV(Y)$ in each chosen pool.
The variance is $O(N^2/Y+N)$ by the bounded changes $N/p+1$,
as in Theorem~\ref{thm:fractional-separation}. This is little-oh
of the square of each expectation since $\log Y=L/k^2$.
Chebyshev's inequality and a finite union bound give simultaneous
success. Since $k=O(\log\log U)$, the loss $e^{O_F(k)}$ is
at most a fixed power of $R(N)$.
\end{proof}

\begin{corollary}[Uniform bound for unbalanced blow-ups]\label{cor:scale478}
For every fixed connected template $F$ with at least two vertices,
all the upper host conclusions of Theorem~\ref{thm:fractional-host}
hold at every order
\[
 N\ge C_F\mathcal H_F(\mathbf n)R(n)^{C_F}.
\]
In particular, for $s=\lfloor m/\log m\rfloor$ as $m\to\infty$,
\[
 m\le h(K_{s,s,m})\ll m(1+\log\log\log m)^C .
\]
\end{corollary}
\begin{proof}
Take the feasible marginals from Lemma~\ref{lem:fractional-profile}.
At $N_0=A\mathcal H_F(\mathbf n)R(n)^B$ for fixed $A,B$,
$\log N_0\le2\log(2n)$ and $R(N_0)\le2R(n)$ for large $n$
since $n\le\mathcal H_F\le n\log(2n)$. The new supply is therefore
$\gg_F A n_j R(n)^{B-C}$ for type $j$. Choose $B>C$ and enlarge
$A$ so that each block supplies at least $rn_j+8$ labels of type
$j$, where $r=|V(F)|$. Excluding the first and last four positions
leaves at least $rn_j$ labels. Choose the prescribed root in the
first block. In the second block process types in nondecreasing
order of $n_j$. At most $(r-1)n_j$ labels have been used before
type $j$, leaving at least $n_j$ choices even for overlapping pools.
The supply bound is eventually increasing in
$N$ uniformly in $0\le1-\theta_j\le1$ by logarithmic differentiation.
Enlarge $A$ also to ensure $N_0\ge8n$. For even orders at least
$\lceil N_0\rceil$ apply the two-block construction of
Theorem~\ref{thm:fractional-host}. For odd $N\ge\lceil N_0\rceil+1$
the even construction applies at $N-1$, leaving the final label
for the pendant vertex. Increase $C_F$ to absorb this extra unit,
rounding and bounded orders. For the triangle template the subset-product
scale is $O(m)$ by Corollary~\ref{cor:multiple-small-parts} and its
proof, or directly by taking all marginal mass on the largest part
and $H$ a sufficiently large multiple of $m$.
\end{proof}

\chapter{Two-terminal graphs and concatenation}\label{nav:chap:two-terminal}

\section{Two-terminal uniformly prime graphs}\label{nav:sec:two-terminal}\label{sec:two-terminal}
\begin{definition}[Two-terminal uniform primality]\label{def:two-terminal}
A graph with distinct specified vertices $u,v$ is \emph{two-terminal uniformly prime} if for every positive integer $a$ it has an $a$-prime labeling with $f(u)=a$ and $f(v)=a+|V(H)|-1$.
\end{definition}
\begin{proposition}\label{prop:terminal-degrees}
Both terminals have degree at most one; in a connected two-terminal uniformly prime graph they have degree exactly one.
\end{proposition}
\begin{proof}
Put $M=\operatorname{lcm}(1,\ldots,N-1)$, where $N=|V(H)|\ge2$. In the interval beginning at $M$, the only possible neighbor label of $M$ is $M+1$, since $\gcd(M,M+j)=j$ for $1\le j<N$. In the interval ending at $2M$, which begins at the positive integer $2M-N+1$, the only possible neighbor label of $2M$ is $2M-1$, by the same argument. Connectivity gives the lower bound one.
\end{proof}

\begin{theorem}[Power-of-two backbone]\label{thm:two-terminal-backbone}
Let $F$ have ordered vertices $v_0,\ldots,v_{m-1}$, $m\ge3$, containing the spanning path in this order. Suppose every edge has index difference a power of two, and the first and last vertices have degree one in $F$. Then $F\circ K_1$ is two-terminal uniformly prime with the pendant neighbors of $v_0,v_{m-1}$ as terminals.
\end{theorem}
\begin{proof}
Partition the interval into consecutive pairs and label $v_i$ by the odd member of pair $i$, its leaf by the even member. All edges are coprime. If $a$ is odd, swap the first pair's labels; the sole affected backbone edge now has labels $a+1,a+2$. If $a$ is even, swap the last pair's labels; the sole affected backbone edge has labels $a+2m-3,a+2m-2$. In either case the terminals receive the two extremes and all edges remain coprime.
\end{proof}

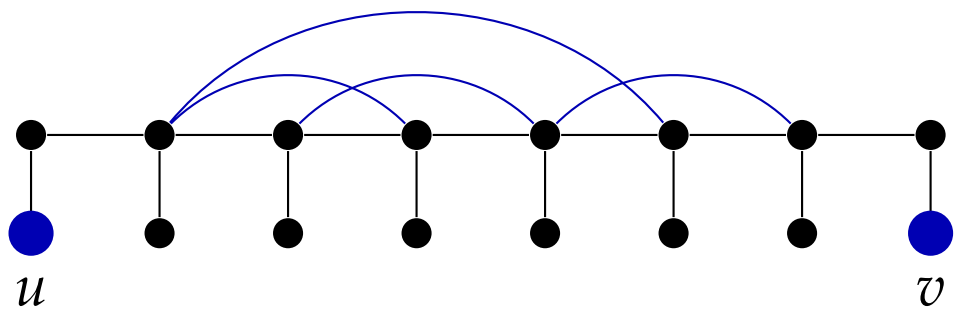
\begin{figure}[htbp]
\centering
\begin{tikzpicture}[v/.style={circle,fill=black,inner sep=2pt},t/.style={circle,fill=blue!70!black,inner sep=3pt}]
\foreach \i in {0,...,7}{\node[v] (b\i) at (\i*.85,0) {};\node[v] (l\i) at (\i*.85,-.65) {};\draw (b\i)--(l\i);}
\foreach \i in {0,...,6}{\pgfmathtruncatemacro{\j}{\i+1}\draw (b\i)--(b\j);}
\draw[blue!70!black] (b1) to[bend left=45] (b3) (b2) to[bend left=45] (b4) (b4) to[bend left=45] (b6) (b1) to[bend left=50] (b5);
\node[t,label=below:$u$] at (l0) {};\node[t,label=below:$v$] at (l7) {};
\end{tikzpicture}
\caption[Two-terminal corona with dyadic chords]{A two-terminal corona with power-of-two backbone chords. The two extreme backbone vertices have degree one before the leaves are attached.}\label{fig:two-terminal-backbone}
\end{figure}

\begin{theorem}[Concatenation]\label{thm:two-terminal-concat}
Let $(H_i,u_i,v_i)$, $1\le i\le t$, be disjoint two-terminal uniformly prime graphs. Join $v_i$ to $u_{i+1}$ by internally disjoint paths of arbitrary positive lengths $\ell_i$. The resulting graph is two-terminal uniformly prime with terminals $u_1,v_t$.
\end{theorem}
\begin{proof}
Partition the interval in order into blocks of sizes $|V(H_i)|$, separated by intervals of sizes $\ell_i-1$. Apply the two-terminal property to each graph block and label the internal path vertices in increasing order. Every edge of a connecting path joins consecutive integers, and the outer terminals receive the extremes.
\end{proof}

\begin{theorem}[Universal two-terminal extension]\label{thm:universal-two-terminal}
Let $G$ be a connected graph of order $n\ge2$ and let $v_1,v_n$ be any two distinct vertices. For every sufficiently large $q$, attach $(\mathcal C_q,z_{q-1})$ at every vertex of $G$. The resulting graph is two-terminal uniformly prime with terminals $w_0$ in the copies attached at $v_1,v_n$, respectively. Such cycle-preserving two-terminal extensions exist at every sufficiently large order.
\end{theorem}
\begin{proof}
Order the vertices with the prescribed vertices first and last. Partition the interval into blocks of length $2q$. Apply Lemma~\ref{lem:restricted-roots} with $r=1$ and $h=4$. In the first block use the permutation of Lemma~\ref{lem:flexible-endpoint} starting with the two smallest odd labels, which is possible because the representative index is at least two. In the last block use the reflected permutation starting with the two largest odd labels, possible because the representative is outside the last two pairs. Use the ordinary permutation in the other blocks. Label all leaves by the even partners. If the smallest interval label $a$ is odd, swap the first backbone label and its leaf label in the first block. The only affected backbone edge then joins $a+1$ and $a+2$. If the largest interval label $B$ is odd, perform the analogous swap in the last block; the affected edge joins $B-1$ and $B-2$. Neither swap changes a representative. All original edges are coprime, and the two terminals receive $a,B$. For any additional $d$ vertices, attach a path of length $d$ at the first terminal and designate its outer endpoint as the new terminal. Label the original extension with the final $2qn$ integers and the added path in increasing order from the new terminal. The joining edge is consecutive. The cycles are unchanged.
\end{proof}

\begin{corollary}[Chains of arbitrary cores]\label{cor:core-chains}
For any finite sequence of connected graphs $G_i$ of order at least two, there exist tree extensions $H_i$ such that joining successive extensions by paths of arbitrary positive lengths gives a connected uniformly prime graph $H$. Its cyclomatic number is $\sum_i\beta(G_i)$, where $\beta(G)=|E(G)|-|V(G)|+1$ for connected graphs.
\end{corollary}
\begin{proof}
Apply Theorems~\ref{thm:universal-two-terminal} and~\ref{thm:two-terminal-concat}. All connecting edges are bridges, and all original cycles are preserved.
\end{proof}

\begin{figure}[htbp]
\centering
\begin{tikzpicture}[t/.style={circle,fill=blue!70!black,inner sep=2.5pt},v/.style={circle,fill=black,inner sep=1.7pt}]
\foreach \i/\x in {1/0,2/3.2,3/6.4}{
\draw[rounded corners=5pt] (\x-.8,-.65) rectangle (\x+.8,.65);
\node[t,label=below:$u_{\i}$] (u\i) at (\x-.8,0) {};
\node[t,label=below:$v_{\i}$] (v\i) at (\x+.8,0) {};
\node at (\x,0) {$H_{\i}$};}
\foreach \i/\j in {1/2,2/3}{\draw (v\i)--(u\j) node[midway,v] {} node[midway,above=5pt] {$\ell_{\i}$};}
\end{tikzpicture}
\caption[Concatenation of two-terminal hosts]{Concatenation of two-terminal extensions of arbitrary cores. Each connecting segment represents a path of the indicated length, with internal vertices suppressed.}\label{fig:core-chains}
\end{figure}
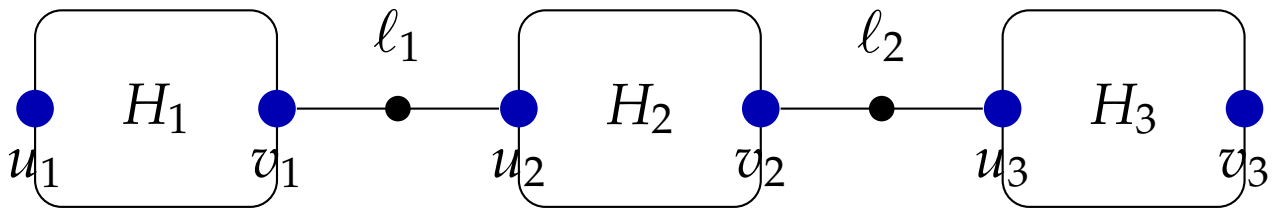

Theorem~\ref{thm:universal-pendant} and the subsequent construction resolve existence of an extension using a single pendant path at each original vertex, without prescribed terminal labels.

\begin{theorem}[Quantitative two-terminal extensions with degree overhead one]\label{thm:two-terminal-quantitative}
Let $G$ be a connected graph of order $n\ge2$, and let $u,v$ be distinct prescribed vertices of $G$. For an absolute constant $C$, every order $N\ge Cn^2(\log(2n))^2$ admits a two-terminal uniformly prime induced extension of $G$ preserving all its cycles, in which each original vertex acquires exactly one new neighbor. The new terminals lie in the trees attached at $u,v$, respectively, all other original vertices receive a single leaf, and the maximum degree is at most $\max\{4,\Delta(G)+1\}$. If $G$ is $r$-colorable for some fixed $r\ge2$, the host-order threshold improves to
\[
 N\ge C_r n(\log(2n))^{1-1/r}.
\]
If $G$ has minimum vertex-cover size $t$, a further sufficient threshold is
\[
 N\ge C'\bigl(n+t^2(\log(t+2))^2\bigr).
\]
\end{theorem}
\begin{proof}
First suppose $N$ is even, and put $M=N-2$. Reserve the first and last labels of an arbitrary $N$-label interval for two new terminal leaves. Choose a power of two $L\in[M/8,M/4]$ and partition the middle interval of length $M$ into three blocks in order of lengths $L,M-2L,L$. Let $q=L/2$ and $s=(M-2L)/2-(n-2)$. For sufficiently large $N$ in the indicated ranges, $q\ge3$ and $s\ge2$.

The graph is fixed independently of the labels. Attach a path corona $\mathcal C_q$ at each of $u,v$, identifying its last leaf with the corresponding original vertex. Attach one single leaf at each remaining original vertex. Add another corona $\mathcal C_s$ and join its first backbone vertex to the first backbone vertex of the corona at $u$. Add a new terminal leaf at the first backbone vertex of each of the two outer coronas. The order is
\[
 2+2L+2(n-2)+2s=N.
\]
All the attachments are trees meeting $G$ in precisely their own roots; in particular the middle corona is joined only to the attachment at $u$, not to the one at $v$. Hence no new cycle is formed. At every original vertex the degree increases by one, and the maximum auxiliary degree is at most four, attained only possibly at the first backbone vertex of the left corona.

We require a root label of residue $7\bmod30$ in the left block for $u$, a root label of residue $23\bmod30$ in the right block for $v$, and $n-2$ labels of residue $1\bmod4$ in the middle block for the remaining original vertices, all outside the first and last four positions of their blocks. For arbitrary $G$, these labels can be chosen pairwise coprime by Corollary~\ref{cor:multi-distinguished-roots} for $n\le c\sqrt M/\log M$ with sufficiently small $c>0$. For fixed $r$-colorable $G$, instead choose a proper $r$-coloring and apply Corollary~\ref{cor:sep-residue} to the three blocks with the indicated reduced classes (and allow empty color classes). Choose the two distinguished labels with the respective colors, and greedily choose the remaining middle-block labels with their graph colors. The same argument as in Theorem~\ref{thm:colored-augmentation} supplies coprime labels on all original edges whenever $n\le c_r M/(\log M)^{1-1/r}$. Finally, to obtain the vertex-cover bound, take a minimum cover augmented by the two distinguished vertices, of size at most $t+2$. Use Lemma~\ref{lem:cover-roots} with two distinguished outer blocks and the bulk middle block (the order of subintervals in that lemma can be chosen arbitrarily). Assign the mutually coprime root labels to the augmented cover and the compatible further labels to its independent complement. The required numerical conditions hold by the argument of Theorem~\ref{thm:cover-sensitive-extension}.

Label the left corona using Lemma~\ref{lem:odd-leaf-root}, whose first backbone vertex receives the smallest odd label of its block and whose root receives the selected label. For the right corona use its reflected version: write the odd labels in decreasing order as $b-2i$, $0\le i<q$, and let the selected root label be $y=b-2k$ with $1\le k\le q-3$. Use the flexible-endpoint ordering of the indices followed by the same swap of the last backbone and leaf labels. The previous backbone label before the swap is $y-4$ and the even partner of $y$ is $y\pm1$. Their difference is three or five, and $y-4\equiv19\bmod30$ is divisible by neither three nor five. Thus the swap is valid, and the first backbone vertex of the right corona receives the largest odd label of its block.

In the middle block pair consecutive labels, give each chosen root its even partner on its pendant leaf, and remove these pairs. Since the selected odd labels are one modulo four, consecutive removed pairs do not occur; the first and last pairs remain. The remaining odd labels in increasing order and their even partners label the middle corona. Its first backbone label and the first backbone label of the left corona are odd and differ by the power of two $L$. All these internal and joining edges are coprime. Assign the two reserved labels to the terminal leaves. Their respective backbone neighbors receive the smallest and largest odd labels among the $M$ unreserved labels, so each terminal edge has difference one, or difference two with both endpoints odd. The terminals receive precisely the required extremes, and this is a bijective labeling.

For odd $N$, use the even construction at order $N-1$, adding a leaf to the first terminal and declaring it to be the new terminal. On each interval, label the even graph on its last $N-1$ labels and the added vertex with the first label. The additional edge is consecutive, and all the structural properties are preserved. Finally, the numerical conditions on $n,M$ follow from the proposed thresholds by the monotonicity estimates in Corollary~\ref{cor:polynomial-mu} and Theorem~\ref{thm:colored-augmentation} (enlarging the constants to cover the two reserved labels and odd-order adjustment).
\end{proof}

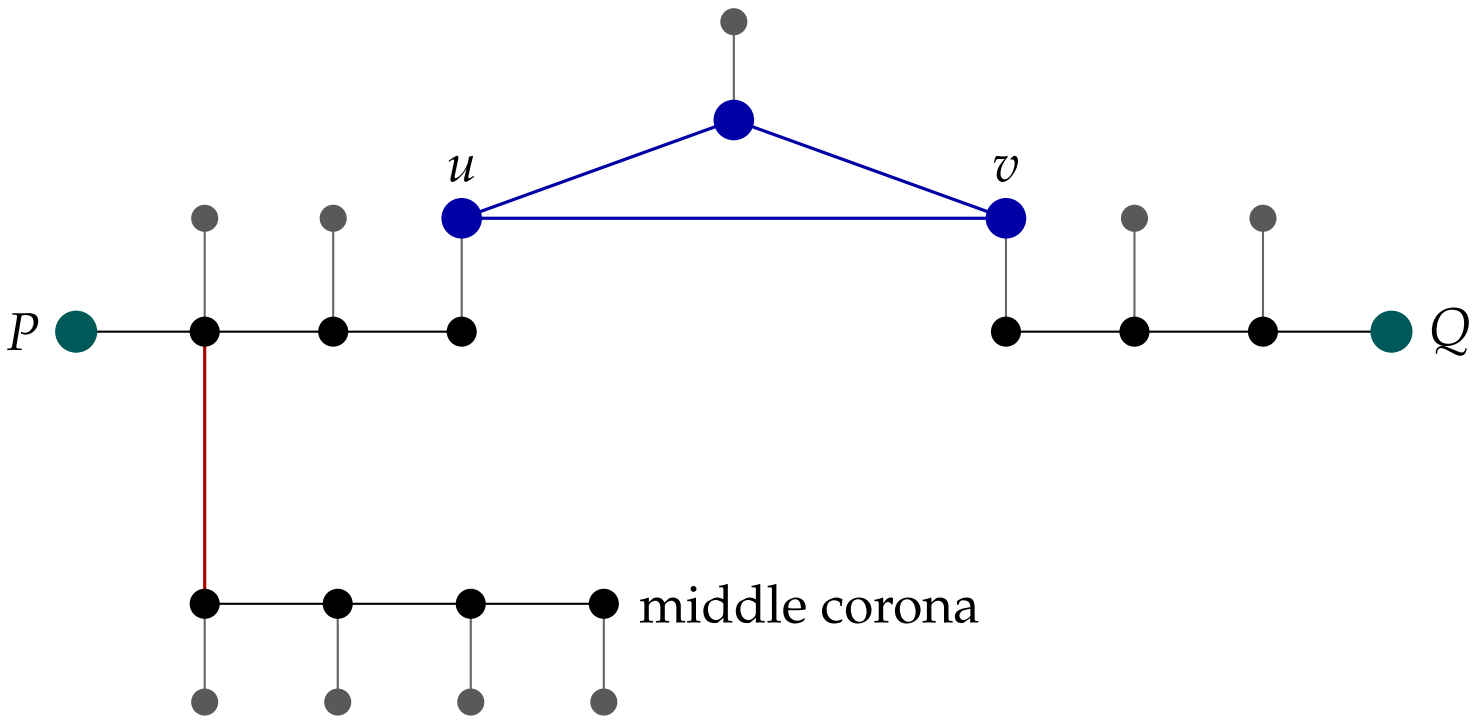
\begin{figure}[!htbp]
\centering
\begin{tikzpicture}[x=1cm,y=1cm,font=\small,dot/.style={circle,fill=black,inner sep=2pt},core/.style={circle,fill=blue!65!black,inner sep=2.7pt},leaf/.style={circle,fill=black!65,inner sep=1.8pt},term/.style={circle,fill=teal!70!black,inner sep=2.8pt},num/.style={circle,draw,fill=white,inner sep=1.5pt,minimum size=5.5mm},numblue/.style={num,draw=blue!70!black,fill=blue!9},numred/.style={num,draw=red!65!black,fill=red!8},boxnode/.style={rectangle,rounded corners=2pt,draw,fill=white,inner sep=3pt},blue/.style={blue!65!black,semithick},light/.style={black!60},red/.style={red!65!black,semithick}]
\coordinate (l0) at (0.000,1.150);
\coordinate (l1) at (0.850,1.150);
\coordinate (l2) at (1.700,1.150);
\coordinate (ll0) at (0.000,1.900);
\coordinate (ll1) at (0.850,1.900);
\coordinate (ll2) at (1.700,1.900);
\coordinate (r0) at (7.000,1.150);
\coordinate (r1) at (6.150,1.150);
\coordinate (r2) at (5.300,1.150);
\coordinate (rl0) at (7.000,1.900);
\coordinate (rl1) at (6.150,1.900);
\coordinate (rl2) at (5.300,1.900);
\coordinate (g) at (3.500,2.550);
\coordinate (gleaf0) at (3.500,3.200);
\coordinate (termL) at (-0.850,1.150);
\coordinate (termR) at (7.850,1.150);
\coordinate (m0) at (0.000,-0.650);
\coordinate (m1) at (0.880,-0.650);
\coordinate (m2) at (1.760,-0.650);
\coordinate (m3) at (2.640,-0.650);
\coordinate (ml0) at (0.000,-1.300);
\coordinate (ml1) at (0.880,-1.300);
\coordinate (ml2) at (1.760,-1.300);
\coordinate (ml3) at (2.640,-1.300);
\draw (l0)--(l1);
\draw (l1)--(l2);
\draw[light] (l0)--(ll0);
\draw[light] (l1)--(ll1);
\draw[light] (l2)--(ll2);
\draw (r0)--(r1);
\draw (r1)--(r2);
\draw[light] (r0)--(rl0);
\draw[light] (r1)--(rl1);
\draw[light] (r2)--(rl2);
\draw[light] (g)--(gleaf0);
\draw[blue] (ll2)--(rl2);
\draw[blue] (ll2)--(g);
\draw[blue] (rl2)--(g);
\draw (termL)--(l0);
\draw (termR)--(r0);
\draw (m0)--(m1);
\draw (m1)--(m2);
\draw (m2)--(m3);
\draw[light] (m0)--(ml0);
\draw[light] (m1)--(ml1);
\draw[light] (m2)--(ml2);
\draw[light] (m3)--(ml3);
\draw[red] (l0)--(m0);
\node[dot] at (l0) {};
\node[dot] at (l1) {};
\node[dot] at (l2) {};
\node[leaf] at (ll0) {};
\node[leaf] at (ll1) {};
\node[core] at (ll2) {};
\node[above=3pt] at (ll2) {$u$};
\node[dot] at (r0) {};
\node[dot] at (r1) {};
\node[dot] at (r2) {};
\node[leaf] at (rl0) {};
\node[leaf] at (rl1) {};
\node[core] at (rl2) {};
\node[above=3pt] at (rl2) {$v$};
\node[core] at (g) {};
\node[leaf] at (gleaf0) {};
\node[term] at (termL) {};
\node[left=3pt] at (termL) {$P$};
\node[term] at (termR) {};
\node[right=3pt] at (termR) {$Q$};
\node[dot] at (m0) {};
\node[dot] at (m1) {};
\node[dot] at (m2) {};
\node[dot] at (m3) {};
\node[leaf] at (ml0) {};
\node[leaf] at (ml1) {};
\node[leaf] at (ml2) {};
\node[leaf] at (ml3) {};
\node at (4.000,-0.650) {middle corona};
\end{tikzpicture}
\caption[Quantitative two-terminal induced host]{Structure of the quantitative two-terminal host for a triangular core (blue): a corona at each prescribed vertex $u,v$, single leaves at other core vertices, and a middle corona joined only to the left attachment. Teal leaves receive the extreme labels.}
\label{fig:two-terminal-concentrated-host}
\end{figure}

\begin{corollary}[Typical two-terminal extensions]\label{cor:typical-two-terminal}
There is an absolute constant $C$ such that, given a connected core $G$ of order $n\ge2$ and two prescribed distinct original vertices, every $N\ge Cn\log(2n)$ admits a fixed induced host of order $N$ with the structural properties of Theorem~\ref{thm:two-terminal-quantitative}. For a proportion $1-O(1/\log N)$ of starts it admits a prime labeling by the corresponding interval with the two terminals receiving its first and last labels, respectively.
\end{corollary}
\begin{proof}
For even $N$ take the fixed three-block host of Theorem~\ref{thm:two-terminal-quantitative} and omit the two reserved endpoint labels. Use Theorem~\ref{thm:typical-blocks} in the trimmed blocks with the three reduced classes specified in that proof. The first and last blocks supply the two distinguished roots, and the middle block supplies $n-2$ more, all mutually coprime, for all but $O(1/\log N)$ of starts. The numerical condition follows as in Corollary~\ref{cor:typical-extension}. The remaining corona and terminal labeling is unchanged. For odd $N$ use the terminal-leaf padding on the last $N-1$ labels. As before, each successful even-order event produces a successful padded labeling. On a common multiple of the periods this gives at least the same success proportion; periodicity of the padded graph then gives that lower bound over $\Pi_{<N}$.
\end{proof}

\begin{corollary}[Two-scale two-terminal extensions]\label{cor:two-scale-two-terminal}
Under the hypotheses and sufficient order of Theorem~\ref{thm:two-scale-host}, a two-terminal uniformly prime extension is also possible with the degree and cycle conditions of Theorem~\ref{thm:two-terminal-quantitative}, for any two distinct prescribed core vertices.
\end{corollary}
\begin{proof}
Reserve the two terminal labels and on the remaining interval use the fixed three-block construction of Theorem~\ref{thm:two-terminal-quantitative}. Theorem~\ref{thm:two-scale-selection} allows any assignment of blocks to vertices, so it supplies the required reduced classes $7\bmod30$, $1\bmod4$, and $23\bmod30$ (with the same fixed margins) independently of the membership of the two distinguished vertices in $U$. The existing corona construction and terminal labeling apply, as does its odd-order padding. Increasing the constant accommodates both the reserved endpoints and the possible loss of one label in padding.
\end{proof}

\begin{corollary}[Degeneracy-sensitive two-terminal extensions]\label{cor:degenerate-two-terminal}
Under the structural requirements of Theorem~\ref{thm:two-terminal-quantitative}, if the prescribed connected core $G$ is $D$-degenerate, a sufficient host-order threshold is also
\[
 N\ge C_\varepsilon\left(n\log(D+2)+(D+1)^{2+\varepsilon}\right)
\]
for each $\varepsilon>0$. In particular, cores of bounded degeneracy admit two-terminal extensions of linear order, with degree overhead one at each original vertex.
\end{corollary}
\begin{proof}
For even $N$ reserve the terminal labels and apply Theorem~\ref{thm:degenerate-selection} inside the remaining interval of length $M=N-2$, with the three prescribed blocks and respective reduced classes $7\bmod30$, $1\bmod4$, $23\bmod30$ from the proof of Theorem~\ref{thm:two-terminal-quantitative}. Their lengths are at least $M/8$; the boundary exclusion is four. Assign the two distinguished vertices to the outer blocks and all other vertices to the middle block. The root labels are coprime across the original edges. The same fixed graph and all the internal, joining and terminal-edge labelings of that theorem apply without change. For odd $N$ use its terminal-leaf padding. Increasing the constant absorbs the reserved labels and odd-order adjustment and ensures the required corona lengths.
\end{proof}

\begin{corollary}[Unbalanced color classes in two-terminal extensions]\label{cor:unbalanced-two-terminal}
The sufficient host-order thresholds in Theorem~\ref{thm:unbalanced-extension}, with possibly larger constants, also hold for the two-terminal extensions of Theorem~\ref{thm:two-terminal-quantitative}. In particular, for connected bipartite cores with part sizes $a,b$ and any two prescribed distinct original vertices, the sufficient threshold is $C(a+b+\sqrt{ab\log(2(a+b))})$. For $K_{a,b}$ this is the optimal order of the threshold up to constants.
\end{corollary}
\begin{proof}
Use the three blocks in the proof of Theorem~\ref{thm:two-terminal-quantitative} after reserving the two terminal labels, with respective reduced classes $7\bmod30$, $1\bmod4$, $23\bmod30$. The pattern-averaged theorem~\ref{thm:pattern-averaged-separation} is simultaneous in these three blocks; in the loss-free cases use Theorem~\ref{thm:weighted-separation} instead. The supply calculation is therefore the same as in Theorem~\ref{thm:unbalanced-extension}, with the middle interval of length $N-2$. Choose eligible labels for the two distinguished vertices in their outer blocks, and choose the remaining labels in the middle block class by class in nondecreasing order of their class sizes, as in Theorem~\ref{thm:unbalanced-extension}. Each selected core edge has coprime labels. The same fixed corona construction and terminal labeling, including odd-order padding, apply. Increasing the constants covers the reserved labels and boundary exclusions. The lower bound of Corollary~\ref{cor:unbalanced-bipartite-host} applies even without terminal restrictions.
\end{proof}

\begin{corollary}[Two-terminal extensions with exceptional roots]\label{cor:hybrid-two-terminal}
The host-order threshold of Theorem~\ref{thm:hybrid-extension} also suffices for the two-terminal construction of Theorem~\ref{thm:two-terminal-quantitative}, with constants enlarged to allow its three blocks and reserved terminal labels.
\end{corollary}
\begin{proof}
In the three-block construction, prescribe an exceptional representative in an outer block precisely when its corresponding original vertex lies in $U$. Choose all other exceptional representatives in the middle block using Lemma~\ref{lem:good-exceptional-roots}. Next use loss-free weighted color separation (or the single reduced class if $s=1$) and delete conflicts with the exceptional roots, exactly as in Theorem~\ref{thm:hybrid-extension}. The ordinary distinguished representatives, if any, can be selected in their prescribed blocks, and the rest are selected class by class in the middle block. The two-terminal corona labeling and odd-order padding are unchanged. The numerical condition is unaffected up to constants by the two reserved terminal labels.
\end{proof}

Together with Corollary~\ref{cor:sharp-colored-augmentation}, this shows that the exponent $1-1/r$ in the worst-case two-terminal host order for fixed $r$ is optimal: the lower bound for a balanced complete $r$-partite core holds even without prescribed terminals or degree restrictions. Theorem~\ref{thm:two-terminal-concat} can therefore be applied with near-linear quantitative host bounds for chains of bounded-chromatic cores.

\section{A finite extremal benchmark for prescribed terminals}\label{nav:sec:terminal-minimum}
For a connected core $G$ and distinct vertices $u,v$, let $h_2^*(G;u,v)$ denote the minimum order under the structural requirements of Theorem~\ref{thm:two-terminal-quantitative}: each original vertex acquires exactly one new neighbor, all nondesignated vertices acquire a single leaf, the designated roots support trees containing the new leaf terminals, and the same degree and cycle conditions hold. This is a restricted host-order invariant.
\begin{proposition}\label{prop:terminal-arithmetic-lower}
For all such cores of order $n$,
\[
 h_2^*(G;u,v)\ge\max\{2n,\rho_{\rm int}(G)+2\}.
\]
\end{proposition}
\begin{proof}
The disjoint tree attachments use at least one new vertex per original vertex. The prescribed terminals occupy the two extreme labels, so the core must admit a coprime injection in each interior interval of length $N-2$. All interior starts at least two are covered, and start one follows by periodicity. Thus $N-2\ge\rho_{\rm int}(G)$.
\end{proof}
\begin{theorem}[The complete five-vertex core]\label{thm:K5-terminal-minimum}
For distinct $u,v\in V(K_5)$ one has $h_2^*(K_5;u,v)=13$.
\end{theorem}
\begin{proof}
Use original vertices $0,\ldots,4$, with designated vertices 0 and 1. The nondesignated vertices each have one new leaf. The two designated attachments are rooted trees of root degree one and with a marked new leaf. At orders 10, 11 and 12 there are respectively one, two and five possible ordered attachment pairs. Write $S$ for a single terminal leaf, $P_j$ for a terminal path of length $j$, and $Y$ for an attachment consisting of a neighbor of the root with two leaves, one marked. The failures are certified at the following starts:
\begin{center}
\begin{tabular}{rrrr}\toprule
Order & Left & Right & Failure start\\\midrule
10&$S$&$S$&7\\11&$S$&$P_2$&20\\11&$P_2$&$S$&60\\12&$S$&$Y$&55\\12&$S$&$P_3$&55\\12&$P_2$&$P_2$&55\\12&$Y$&$S$&264\\12&$P_3$&$S$&264\\\bottomrule
\end{tabular}
\end{center}
The complete shape list follows by enumerating all possible attachment sizes and rooted trees with at most three new vertices. The program \texttt{verify\_small\_terminal\_hosts.py} checks the shapes by parent sequences (parents preceding children) and recursively sorted marked-tree encodings, and tests all possible assignments with the endpoint labels fixed. An independent direct negative search in \texttt{verify\_k5\_terminal.py} fixes the two extremes, enumerates every five-clique in the remaining interval and every assignment of its vertices and remaining labels; it verifies all eight failures.

For order 13 take the complete graph on $0,\ldots,4$ and the extra edges
\[
 \{(0,5),(1,6),(6,7),(6,8),(6,9),(2,10),(3,11),(4,12)\}.
\]
The terminals are 5 and 7. Every original vertex acquires one neighbor; the nondesignated attachments are single leaves; the new maximum auxiliary degree is four. The original degree becomes five, and no new cycle occurs. The file \texttt{k5\_terminal\_certificate.csv} lists a coprime bijective labeling with the prescribed extremes at each of the 2310 positive starting residues modulo the product of primes below 13. The standalone \texttt{verify\_k5\_terminal\_certificate.py} checks all rows, all edges, and both endpoint labels. Periodicity proves the upper bound, and the smaller-shape failures prove equality.
\end{proof}

\section{Uniform preservation under rooted products}\label{sec:affine-rooted-products}

We now treat simultaneous attachments of the same order at every core vertex, with no lower bound on the attachment order in terms of the core. The single-path superposition in Vijayalakshmi--Arockiamary~\cite[Theorem 3.2.1]{VijayalakshmiArockiamary2021Operations} chooses a labeling and a vertex at its numerical extreme; it does not give a fixed rooted product at all vertices. The cyclic-snake corona constructions of Arockiamary--Vijayalakshmi~\cite[Theorems 3.6--3.10]{ArockiamaryVijayalakshmi2023Snakes} concern particular cores. The affine transfer below applies to arbitrary cores and permits weaker arithmetic hypotheses on them.

For $q\ge2$ write $\tau^{(q)}(G)$ for the least number of offset templates of $G$ such that, for every positive start $B$, some template has no common prime divisor outside the prime divisors of $q$ on any edge. As with $\tau$, assign the value infinity if no such cover exists. In particular, $\tau^{(q)}(G)\le\tau(G)$; it depends only on the prime support of $q$.

\begin{lemma}[Affine transfer]\label{lem:affine-rooted-transfer}
For $n=|V(G)|$, the templates counted by $\tau^{(q)}(G)$ are precisely the covers for coprime bijections onto the progressions
\[
 u,u+q,\ldots,u+(n-1)q,\qquad u\ge1,\quad \gcd(u,q)=1,
\]
where a template specifies the index of each vertex.
\end{lemma}
\begin{proof}
Given such a progression, choose a positive $B$ by the Chinese remainder theorem with $qB\equiv u\pmod p$ for all primes $p<n$ not dividing $q$. Any common prime on an edge of the progression cannot divide $q$, and, since the two indices are distinct, must divide their difference, of magnitude less than $n$. Thus the common-prime condition at this $p$ is exactly the same on the two auxiliary labels in $[B,B+n-1]$. A template valid after disregarding prime divisors of $q$ is therefore valid on the progression. Conversely, for a given $B$, prescribe $u\equiv qB\pmod p$ for the primes $p<n$ not dividing $q$, and $u\equiv1\pmod p$ for all $p\mid q$. A positive solution exists and the same equivalence transfers the progression cover to the relaxed interval problem. The statements hold for each individual template, hence for its entire cover.
\end{proof}

For each vertex $v$ of a graph $G$, take a rooted graph $(H_v,t_v)$ of common order $q$, disjoint from the others before identifying $t_v$ with $v$. Retain all edges of $G$; call the resulting graph the rooted product with these attachments.

\begin{theorem}[Common-offset rooted products]\label{thm:affine-rooted-products}
Suppose $\tau^{(q)}(G)<\infty$. Suppose also that for each residue $a\bmod q$ there is a common offset $r\in\{0,\ldots,q-1\}$ with $\gcd(a+r,q)=1$ such that, for every $v$ and every interval $[b,b+q-1]$ with $b\equiv a\pmod q$, the rooted graph $(H_v,t_v)$ admits a coprime labeling with root label $b+r$. Then the rooted product is uniformly prime, of order $q|V(G)|$.

If all $H_v$ are trees, the product has no cycles outside $G$. If $q$ is a prime power, the hypothesis on the attachments holds whenever the root of each $H_v$ can receive either specified extreme (separately) of every length-$q$ interval.
\end{theorem}
\begin{proof}
Partition any interval of length $qn$ into the $n$ blocks $[a+qi,a+qi+q-1]$, $0\le i<n$. By Lemma~\ref{lem:affine-rooted-transfer}, label the vertices of the core by the progression $a+r+qi$ with all its edges coprime. Place the whole rooted attachment at each vertex in the block containing its assigned root label, using the common-offset hypothesis. This partitions the entire interval bijectively. If the attachments are trees, they meet the core only in their own roots, so all their edges are bridges of their respective components.

If $q=p^h$ is a prime power, at least one of $a$ and $a+q-1\equiv a-1\pmod p$ is not divisible by $p$. Choose the corresponding extreme offset $0$ or $q-1$. This choice works simultaneously in every block, and the stated root-access condition finishes the construction.
\end{proof}

The following local fact permits the same transfer with any odd block order, not just prime powers. Its root prescription is common to all blocks with the same starting residue.

\begin{lemma}[A reduced root position for every odd path order]\label{lem:odd-common-offset-path}
For each odd $q\ge3$ and every residue class $a\bmod q$, there is an even offset $r\in[0,q-1]$ with $\gcd(a+r,q)=1$ such that every positive interval $[b,b+q-1]$ with $b\equiv a\pmod q$ admits a coprime Hamiltonian path starting at $b+r$.
\end{lemma}
\begin{proof}
If either endpoint residue $a,a-1$ is a unit modulo $q$, use the corresponding extreme and the consecutive path. This includes every odd prime power. Among the remaining odd orders less than $33$, only $q=15,21$ are not prime powers. For $q=15$ the residues with both endpoints nonunits are $6,10$; for $q=21$ they are $15,7$. In the respective classes $6$ and $15$, use $r=2$. The root is a unit, and $b+1$ and $b+q-1$ are both nonzero modulo three. The special even-interval cycle of Theorem~\ref{thm:special-even-cycle} on $[b+1,b+q-1]$ contains $\{b+1,b+2\}$. Delete that edge and traverse from $b+2$ to $b+1$, then append $b$. The reflected classes $10$ and $7$ use $r=q-3$: signed reflection takes the start residue to $1-a$, and preserves coprimality. Equivalently, work with the even block $[b,b+q-2]$ and append $b+q-1$ after opening its upper boundary edge.

For $q\ge33$ choose the even integer
\[
 k=\begin{cases}
 8,&q\le105,\\
 12,&107\le q\le1155,\\
 2\lceil\sqrt q/2\rceil,&q\ge1157.
 \end{cases}
\]
Then $Q_k>q-1$: in the first two ranges use $Q_8=105$ and $Q_{12}=1155$, and in the last use~\eqref{eq:tadpole-primorial}, since $k\ge\sqrt q$ and $k\ge12$. Consider the even offsets in the central interval
\[
 2k-4\le r\le q-1-(2k-4).
\]
Their number is $m=(q+1)/2-2k+4$. We show that one makes $a+r$ a unit modulo $q$. The case of one prime divisor has already been handled, so let $w\ge2$ count the distinct prime divisors of $q$. Here all such primes are odd, and the offset progression has difference two. If $w=2$, then $m\ge5$, and the number of nonunits is at most $\lceil m/3\rceil+\lceil m/5\rceil<m$. If $w=3$, then $q\ge105$, and the displayed choices give $m\ge34$. Inclusion--exclusion bounds the number of units below by
\[
 m\prod_{p\mid q}(1-1/p)-2^w\ge m/(w+1)-2^w>0.
\]
The product bound follows by listing the distinct primes in increasing order. For $w\ge4$ one has $q\ge1155$, and the choices of $k$ give $m\ge q/3$. Indeed this holds directly for $q=1155$, and for $q\ge1157$ we have $2k-4\le2\sqrt q$ and $q/2-2\sqrt q\ge q/3$. Since the four smallest odd primes have product $1155$ and each further distinct prime is at least $13$, we have
\[
 q/3\ge385\cdot13^{w-4}>(w+1)2^w.
\]
Inclusion--exclusion again gives a unit. Choose one such offset using only $a\bmod q$.

If $b$ is odd, the odd interval has a Hamiltonian cycle by Theorem~\ref{thm:interval-hamiltonicity}, which can be opened at $b+r$. If $b$ is even, the endpoints and $b+r$ are all even, and the two margins are at least $2k-4$. Lemma~\ref{lem:central-odd-even} supplies the required Hamiltonian path. This proves the statement for every start in the residue class.
\end{proof}

\begin{theorem}[Preservation by common pendant paths]\label{thm:common-path-preservation}
Let $G$ be any uniformly prime graph and attach one pendant path of common positive length $\ell$ at each of its vertices. The resulting graph $G_\ell$ is uniformly prime whenever $\ell$ is even or $\ell=2^h-1$ for $h\ge1$. More generally, in either of these two cases the sufficient condition on the core is $\tau^{(\ell+1)}(G)<\infty$. For every prime power $q=\ell+1$ the template bound
\[
 \tau(G_\ell)\le2\tau^{(q)}(G)\le2\tau(G)
\]
holds with the usual convention for infinity.
\end{theorem}
\begin{proof}
The rooted factor is the path on $q=\ell+1$ vertices rooted at an endpoint. For odd $q$, Lemma~\ref{lem:odd-common-offset-path} meets the hypothesis of Theorem~\ref{thm:affine-rooted-products}. For even prime-power $q$, necessarily a power of two, use the extreme-label case of the same theorem. In fact that extreme case works for every prime power, with the paths labeled in consecutive order in one of the two orientations. For each template of a relaxed cover of $G$, use those two local orientations to form two templates of the product: place the attachment of a core vertex in the block specified by its template index, and give the root the chosen extreme. The arithmetic of Lemma~\ref{lem:affine-rooted-transfer} and the choice of orientation in Theorem~\ref{thm:affine-rooted-products} show that this collection covers all starts. In particular the template bound is valid even when the core itself is not uniformly prime.
\end{proof}

For $q=2^h$ the result includes Theorem~\ref{uni:thm:template-two} but removes dyadic orderability from its existence hypothesis. For example, a uniformly prime core containing $K_4$ cannot be dyadically orderable, yet the common path construction works for it. In particular, the one-leaf corona $G\circ K_1$ preserves uniform primality for every uniformly prime graph. The result for even pendant lengths is independent of the order of the core and of the number of attachments, in contrast to the sufficient large lengths in Theorem~\ref{thm:multi-path-all-lengths}. For odd $\ell$ with $\ell+1$ not a power of two, a different argument is required; the first such case is treated below.

\begin{theorem}[Arbitrary even-order corona attachments]\label{thm:even-rooted-corona-preservation}
Let $q=2m$ with $m\ge1$. If $\tau^{(q)}(G)<\infty$, then identifying the backbone endpoint of a copy of $P_m\circ K_1$ with every vertex of $G$ gives a uniformly prime graph $F$ of order $q|V(G)|$, with
\[
 \tau(F)\le q\tau^{(q)}(G).
\]
In particular, this holds for any uniformly prime core and every even attachment order, not necessarily a prime power. All attachment edges are bridges in their respective components.
\end{theorem}
\begin{proof}
For each residue $a\bmod q$ choose the unique offset $r$ with $a+r\equiv1\pmod q$. On each length-$q$ block partition labels into consecutive pairs. Since the chosen root is odd, it belongs to the odd progression of the $m$ pairs. Order those odd labels along the backbone path beginning with the chosen root, using Lemma~\ref{lem:flexible-endpoint} in reverse or reflected reverse order to end at a boundary; if $m=1$ use the singleton. Successive backbone differences are two or four, the even partners on the leaves are consecutive to their odd labels, and the root position is the required one. Hence Theorem~\ref{thm:affine-rooted-products} applies. Once $a\bmod q$ is fixed, the parity and the chosen odd root position are fixed in every block, so one local offset template can be used uniformly for all blocks. Combining these $q$ choices with the relaxed cover gives the template bound.
\end{proof}

\begin{corollary}[Iterated corona with bounded template cost]\label{cor:iterated-corona-template}
For $j\ge1$, let $G^{[j]}$ be obtained from $G$ by repeating $j$ times the operation of adjoining one leaf at each vertex present at that step. If $\tau^{(2)}(G)<\infty$, then $G^{[j]}$ is uniformly prime and
\[
 |V(G^{[j]})|=2^j|V(G)|,\qquad
 \tau(G^{[j]})\le2\tau^{(2)}(G),
\]
uniformly in $j$.
\end{corollary}
\begin{proof}
Write $R_0=K_1$ with its sole vertex as root, and let $R_j=R_{j-1}\circ K_1$ keep the original root. The iterated corona of $G$ is the rooted product with copies of $R_j$ at all vertices. Each $R_j$ has a dyadic ordering with the root at zero: given the ordering of $R_{j-1}$, assign index $2i$ to the old vertex of index $i$ and $2i+1$ to its new leaf. Induction verifies all differences and the root position.

Use blocks of size $q=2^j$. Label the odd members of their consecutive pairs by the dyadic ordering of $R_{j-1}$, increasing or decreasing so that the original root receives the odd extreme of the block, and label the new leaves by their even partners. This gives a coprime labeling by either of two local templates according to the starting parity, for every block. The odd extreme is a unit modulo $q$ and has common offset across the blocks. Apply Theorem~\ref{thm:affine-rooted-products} and combine these two local templates with the relaxed cover. Since $q$ and two have the same prime support, $\tau^{(q)}(G)=\tau^{(2)}(G)$, giving the bound without multiplication of the template count at successive iterations.
\end{proof}

\subsection{The first composite even block order}

The first common pendant length not covered by Theorem~\ref{thm:common-path-preservation} is five. Order-six consecutive blocks have a genuine boundary difficulty: when an interval starts at an odd multiple of every odd prime below the whole interval order, that first label has only one even coprime neighbor. A partition into even-order paths all beginning at odd roots would therefore have to use the first label as a root. The following construction resolves the difficulty by exchanging labels between paths, or, in the completely exceptional case, changing just one root label to an even label.

\begin{lemma}[Six-label paths with a common root progression]\label{lem:six-block-exchange}
Let $n\ge1$, $N=6n$, and let $a$ be odd with $3\mid a$. For the interval $[a,a+N-1]$, put $y_i=a+6i+2$, $0\le i<n$. If some odd prime $p<N$ does not divide $a$, the interval can be partitioned into $n$ coprime paths of six vertices, starting at the respective $y_i$.

If every odd prime $p<N$ divides $a$, the same assertion holds after replacing $y_0=a+2$ by $x=a+3$. Moreover $x$ is coprime to every $y_i$ with $i\ge1$.
\end{lemma}
\begin{proof}
We describe labels by their offsets from $a$. All paths listed below alternate actual parity. A block of six offsets starting at $b=6i$, with $5\nmid a+b$, has the path
\[
 (b+2,b+3,b+4,b+5,b,b+1).
\]
The only nonunit difference is five at its fourth edge. Call a block bad if $5\mid a+b$. The bad block indices occur at intervals of five. If a bad block has an unused preceding block, take these two blocks together. Writing $c$ for the offset at the start of the preceding block, use
\begin{equation}\label{eq:six-normal-pair}
 (c+2,c+7,c+6,c+5,c,c+1),\qquad
 (c+8,c+11,c+10,c+9,c+4,c+3).
\end{equation}
Indeed $a+c\equiv9\pmod{15}$. The jumps of length five start at residues $1,4,3$ modulo five, respectively; the length-three jump starts at residue two modulo three. The two paths partition the twelve labels with the prescribed roots. Bad blocks are separated by four good blocks, so these pairings are disjoint. If $5\nmid a$, there is no bad block at index zero, and this suffices for the entire interval.

Suppose henceforth that $15\mid a$. Thus the bad indices are multiples of five. If all odd primes below $N$ divide $a$, use
\[
 (3,2,5,4,1,0)
\]
on the first block instead, now rooted at $x=a+3$. Both nonunit path jumps have difference three and are coprime. Simply use~\eqref{eq:six-normal-pair} at every other bad block and use the good-block path elsewhere. Any common prime of $x$ and a remaining root $y_i$ must be below $N$, by their distinctness. It cannot be two or three, since all $y_i$ are odd and are one or five modulo six (in this orientation they are five modulo six). Any other such prime divides $a$, hence cannot divide $a+3$. This proves the second assertion.

Otherwise let $p<N$ be the least odd prime not dividing $a$. Then $p\ge7$ and every odd prime below $p$ divides $a$. Two offsets of opposite parity with difference less than $p$ therefore give coprime actual labels whenever their offsets are relatively prime: any common odd prime would divide both offsets. We use this for one long join below. All short joins are checked directly using $15\mid a$.

Write either $p=b+5$ or $p=b+1$, where $b=6i$ with $1\le i<n$. In addition to the first block, use the indicated remote block or pair of blocks from the following table; its entries are absolute offsets, with $b$ as just defined. The first path is rooted at offset two, and the other paths begin at their respective original roots.
\[
\begin{array}{c|l}
\text{case} & \text{paths on the affected blocks}\\\hline
\mathrm{A} &
 (2,3,4,5,b,b+1)\\
 & (b+2,b+3,b+4,b+5,0,1)\\[1pt]
\mathrm{B} &
 (2,3,4,5,b,b+1)\\
 & (b+2,b+7,b+6,b+5,0,1)\\
 & (b+8,b+3,b+4,b+9,b+10,b+11)\\[1pt]
\mathrm{C} &
 (2,3,4,5,b,b+5)\\
 & (b+2,b+3,b+4,b+1,0,1)\\[1pt]
\mathrm{D} &
 (2,3,4,5,b-6,b-5)\\
 & (b-4,b-1,b,b+1,0,1)\\
 & (b+2,b+5,b+4,b+3,b-2,b-3)
\end{array}
\]
Case A is $p=b+5$ unless $i\equiv4\pmod5$ and $i+1<n$, in which event use case B, including both blocks $i,i+1$. Because $p>5$ is prime, $5\nmid b$. The jump from offset five to $b$ has difference $b-5=p-10<p$ and its offsets are coprime. The join from $b+5=p$ to zero is coprime by $p\nmid a$. In case B, $b\equiv24\pmod{30}$; the other nonunit jumps have difference five, starting at offsets $b+2,b+8,b+4$, each a unit modulo five.

Case C is $p=b+1$ with $5\nmid b$. Here the first long join again has difference $b-5<p$ and coprime offsets. The additional five-jump from $b$ to $b+5$ is coprime because $5\nmid b$, and the three-jump from $b+4$ to $b+1$ is coprime since $3\mid a+b$. The join from $p$ to zero is coprime. Also $i\not\equiv4\pmod5$, for otherwise $p\equiv0\pmod5$.

Case D is $p=b+1$ with $5\mid b$, hence $i\ge5$. Use blocks $i-1,i$. Now $b$ is a multiple of thirty. The first long join from five to $b-6$ has difference $b-11<p$ and coprime offsets. The jumps of length three start at offsets $b-4,b+2$, which are nonzero modulo three; the length-five jump starts at offset $b+3$, nonzero modulo five. The join from $b+1=p$ to zero is coprime.

In each row the affected blocks are covered exactly once, and the remote paths retain their prescribed roots, with the sole change of the block contents. In cases A and C the selected remote block is good and is not a preceding partner of an unhandled bad block. Case A's last-block exception requires no such partner. Case B covers the bad block immediately after the selected good block, and case D covers a bad block together with its preceding good block. Consequently every remaining bad block has its own unused preceding block, and the disjoint replacements~\eqref{eq:six-normal-pair} complete all paths. This proves the first assertion.
\end{proof}

\begin{theorem}[Preservation by five-edge pendant paths]\label{thm:five-path-preservation}
For every graph $G$ with $\tau^{(6)}(G)<\infty$, attaching a pendant path of length five at every vertex of $G$ produces a uniformly prime graph of order $6|V(G)|$. In particular, this operation preserves uniform primality for every uniformly prime graph.
\end{theorem}
\begin{proof}
Let $n=|V(G)|\ge1$. Take an arbitrary interval of $6n$ consecutive positive integers. Since its order is even, it has exactly one odd extreme. Orient the interval with that extreme first, using negation if necessary; the resulting signed interval is $[a,a+6n-1]$ with $a$ odd. All coprimality arguments and the congruence proof of Lemma~\ref{lem:affine-rooted-transfer} apply to signed labels as well, since only the common prime divisors of distinct labels matter.

If $3\nmid a$, the progression $a+6i$ has first term coprime to six. Use Lemma~\ref{lem:affine-rooted-transfer} and consecutive paths on the six-label blocks. If $3\mid a$, use instead the progression $y_i=a+6i+2$, whose first term is coprime to six. By the same affine transfer, assign these roots to the core so that all its edges are coprime. Apply Lemma~\ref{lem:six-block-exchange}. In the completely exceptional case, replace just the root at index zero by $a+3$; its coprimality to every other root ensures all core edges incident with it remain valid, regardless of the core vertex assigned that index. The constructed paths partition the full label set, so this is a coprime bijection on the rooted product. If the labels were negated, negate them back. No new cycles are introduced.
\end{proof}

\subsection{A two-jump criterion for other even block orders}

The same obstruction to a common odd root progression arises for even block orders having an odd prime divisor. A shifted partition provides an arithmetic sufficient condition that also gives high coverage, independently of the order and structure of the core.

\begin{proposition}[Two-jump preservation on a label interval]\label{prop:two-jump-common-path}
Let $q\ge2$ be even, $G$ have order $n\ge2$, and suppose $\tau^{(q)}(G)<\infty$. Orient the interval of length $N=qn$ with odd start $a$ (allowing signed reflection), and put $A=a+N-1$. The product with pendant paths of length $q-1$ at all vertices admits a coprime labeling on this interval if either $\gcd(a,q)=1$, or there exists $1\le k\le n-1$ with
\[
 \gcd(a,qk-1)=\gcd(A,q(n-k)-1)=1.
\]
\end{proposition}
\begin{proof}
Choose an even offset $0\le r\le q-2$ with $\gcd(a+r,q)=1$; such an offset exists since the residues $a+r$ are all the odd residue classes modulo $q$. The affine transfer supplies core labels $a+r+qi$. For $r=0$ use the consecutive full blocks. Otherwise partition the interval into a prefix of length $r$, then $n-1$ full blocks of length $q$ with the stated roots, followed by a suffix of length $q-r$ beginning at the last root.

Retain the first $q-r$ labels of full block $k-1$, in consecutive order from its root to $a+qk-1$, and then append the whole prefix in increasing order starting at $a$. The join is coprime by the first condition. Traverse the final suffix from its root to $A$, then append the $r$ labels removed from full block $k-1$, starting at $a+qk$. This second join has difference $q(n-k)-1$, so it is coprime by the second condition. Both completed paths have $q$ vertices, and all other blocks are unchanged. Each core root has kept its original label.
\end{proof}

\begin{corollary}[High coverage for every fixed common pendant length]\label{cor:common-path-dense-starts}
Fix an even $q\ge2$. Uniformly for all cores $G$ of order $n$ with $\tau^{(q)}(G)<\infty$, the rooted product with paths of length $q-1$ admits a coprime labeling for a proportion at least
\[
 1-O_q\bigl(1/\log\log n\bigr)
\]
of the starting residues modulo $\prod_{p<qn}p$, as $n\to\infty$.
\end{corollary}
\begin{proof}
Choose $Y=c\log n$ with sufficiently small absolute $c>0$. For every odd prime $p\le Y$ not dividing $q$, exclude the at most two residue classes of $k$ for which either $qk-1$ or $q(n-k)-1$ is zero modulo $p$. At least one residue remains. Choose simultaneous allowed residues by the Chinese remainder theorem. By Chebyshev's bound on the sum of logarithms of primes, their modulus is at most $n^{1/2}$ for a suitably small $c$, so a representative $1\le k\le n-1$ exists for sufficiently large $n$. Primes dividing $q$ divide neither difference; in particular the two differences are odd. Put $d=qk-1$ and $e=q(n-k)-1$. They have no prime factor at most $Y$, and $1\le d,e<qn$.

For a uniformly random start modulo the primorial, conditioned on odd starting parity, the failure probability of the two conditions of Proposition~\ref{prop:two-jump-common-path} is at most
\[
 \sum_{p\mid d}\frac1p+\sum_{p\mid e}\frac1p
 \le \frac{2\log(qn)}{Y\log Y}.
\]
This follows from the Chinese remainder theorem (each odd prime coordinate is uniform under the parity conditioning) and the bound on the number of prime factors exceeding $Y$. For a fixed $q$ the last expression is $O_q(1/\log\log n)$. Signed reflection maps even starting residues bijectively to odd starting residues and preserves the success condition for the graph. Thus the same estimate applies to all starts.
\end{proof}

The density statement is weaker than uniform primality: it does not eliminate exceptional starting residues. Theorem~\ref{thm:five-path-preservation} eliminates them completely for the first missing even block order $q=6$. The next two missing block orders are treated below.

\subsection{Two further composite even block orders}

The next two missing block orders, ten and twelve, admit an all-start construction using the same principle of borrowing labels at a remote prime. In both cases the number of affected blocks is bounded independently of the core order.

\begin{lemma}[Ten- and twelve-label path partitions]\label{lem:ten-twelve-partitions}
Let $q\in\{10,12\}$, $n\ge1$, and $N=qn$. Write $d=5$ for $q=10$ and $d=3$ for $q=12$, and let $a$ be odd and divisible by $d$. There is a partition of $[a,a+N-1]$ into $n$ coprime paths of order $q$ whose initial labels are
\[
 y_i=a+qi+2,\qquad 0\le i<n,
\]
except possibly that $y_0$ is replaced by $a+d$. In that exception the new initial label is coprime to all $y_i$, $i\ge1$. The same statement holds for signed intervals not containing zero.
\end{lemma}
\begin{proof}
Throughout, paths are given by offsets from $a$. Every displayed path alternates offset parity, so there is no obstruction at two. Set $s=3$ for $q=10$ and $s=11$ for $q=12$; these are the only prime divisors of $q-1$. A block beginning at offset $b=qi$ is called bad when $s\mid a+b$. A good block uses the path $(b+2,b+3,\ldots,b+q-1,b,b+1)$, whose sole nonunit difference is $q-1$. The bad block indices form a single residue class modulo $s$ since $s\nmid q$. Each bad block other than zero can be repaired with its preceding block, using the following two paths translated by the offset $c$ of the preceding block:
\[
\begin{array}{c|l}
q & \text{paths on offsets relative to }c\\\hline
10 & (2,3,4,5,6,11,10,9,0,1)\\
   & (12,7,8,13,14,15,16,17,18,19)\\[1pt]
12 & (2,5,8,9,20,19,18,7,6,17,16,15)\\
   & (14,3,4,1,0,11,12,13,10,21,22,23)
\end{array}
\]
For $q=10$, $a+c\equiv5\pmod{15}$; the nonunit differences are five and nine, and the five-jumps start at offsets $6,12,8$, while the nine-jump starts at nine. For $q=12$, $a+c\equiv21\pmod{33}$; every nonunit difference is three or eleven, and the endpoints of the three-jumps are nonzero modulo three, while the eleven-jumps start at offsets $9,18,6,14,0,10$. None of these offsets is one modulo eleven, which is the forbidden starting offset for an eleven-jump. Both pairs partition the indicated $2q$ offsets and have the two prescribed initial positions. The repairs are disjoint because $s\ge3$. If block zero is good this completes the partition.

Suppose then that $s\mid a$. If every odd prime below $N$ divides $a$, use the first-block path
\[
\begin{array}{c|l}
10 & (5,2,3,4,9,8,7,6,1,0)\\
12 & (3,2,5,4,7,6,11,8,9,10,1,0).
\end{array}
\]
Each nonunit difference has prime divisors below $N$ and the corresponding offsets have no common odd divisor, which verifies all the edges in this case. The first offset is $d$. A prime common to $a+d$ and another initial label $y_i$ must be below $N$. It cannot be two, since $y_i$ is odd. Every odd prime below $N$ divides $a$, so the only possible common prime is $d$, which does not divide $y_i\equiv2\pmod d$. The other bad blocks have their own preceding partners. This proves the exceptional assertion.

Otherwise let $p<N$ be the least odd prime not dividing $a$. For $q=10$ one has $p\ge7$, and for $q=12$ one has $p=5,7$ or $p\ge13$. If $p<q$, use the following initial path on the first block, preserving its initial offset two:
\[
\begin{array}{cc|l}
q&p&\text{offsets}\\\hline
10&7&(2,1,0,7,6,5,4,3,8,9)\\
12&5&(2,3,4,1,0,5,6,7,8,9,10,11)\\
12&7&(2,3,4,1,0,7,6,5,8,9,10,11).
\end{array}
\]
The jump $0,p$ works by choice of $p$; the remaining nonunit differences are five for $q=10$ and three for $q=12$, with endpoints nonzero modulo the respective prime. The other bad blocks are again repaired in their disjoint pairs.

It remains to handle $p>q$. Write $p=qi+t_0$ with $i\ge1$ and $1\le t_0<q$. If block $i$ is bad, include it with its preceding block; if it precedes a bad block that exists, include it with that following block. Otherwise include just block $i$. In this way the selected remote region is either a singleton good block not used by any pair, or a whole bad-block repair pair. Let $c$ be its starting offset, let $h$ be its length ($q$ or $2q$), and put $t=p-c$. Since the bad indices are now multiples of $s$, the first block of the selected region is good, $s\nmid c$, and $c\ge q$. In a remote pair $c\equiv-q\pmod{s}$. In particular $p$ is in the remote region and $c<p$.

Use the first-block path
\[
 (2,3,\ldots,q-1,c,c+z),
\]
where $z$ is the odd offset specified below. For the remote region use a path $P$ of order $q-2$ ending at $t$, translated by $c$ and followed by the offsets $0,1$ of the first block; for a pair there is one additional path $Q$ of order $q$ also translated by $c$. The paths $P,Q$ and the two removed offsets $0,z$ (relative to $c$) partition the $h$ offsets. In a pair the two initial positions of $P,Q$ are $2,q+2$. In a singleton the initial position is two. The long join $q-1,c$ is valid: $s\nmid c$ gives $\gcd(q-1,c)=1$, and $0<c-(q-1)<p$, so every possible common odd prime would divide $a$ and both offsets. The other long join from $p=c+t$ to offset zero is valid because $p\nmid a$.

For $q=10$, the possible singleton residues are $c\equiv1,2\pmod3$, and $t$ is one of $1,3,7,9$ subject to $3\nmid c+t$. For a pair $c\equiv2\pmod3$ and $t\in\{3,9,11,17\}$: the other odd offsets are excluded by divisibility of $p$ by three or five. The following are the singleton paths (the first column denotes $c\bmod3$):
\begin{center}\small
\begin{tabular}{ccc l}\toprule
$c$ & $t$ & $z$ & $P$\\\midrule
1&1&3&$(2,7,8,9,6,5,4,1)$\\
1&3&1&$(2,7,8,9,6,5,4,3)$\\
1&7&1&$(2,3,4,5,6,9,8,7)$\\
1&9&1&$(2,3,6,5,4,7,8,9)$\\
2&3&1&$(2,7,8,9,6,5,4,3)$\\
2&9&1&$(2,5,4,3,6,7,8,9)$\\\bottomrule
\end{tabular}
\end{center}
For a pair use $z=1$ and the following paths, with $c\equiv20\pmod{30}$:
\begin{center}\small
\begin{tabular}{cl}\toprule
$t$&$P$ and $Q$\\\midrule
3&$(2,5,6,11,10,9,4,3)$\\
 &$(12,17,16,15,18,19,14,13,8,7)$\\
9&$(2,5,4,3,6,11,10,9)$\\
 &$(12,17,16,15,18,19,14,13,8,7)$\\
11&$(2,5,6,3,4,9,10,11)$\\
 &$(12,17,16,15,18,19,14,13,8,7)$\\
17&$(2,5,4,3,8,13,14,17)$\\
 &$(12,7,6,9,10,11,16,15,18,19)$\\\bottomrule
\end{tabular}
\end{center}
All these short differences, including the pair $0,z$ in the first path relative to $c$, belong to $\{1,3,5\}$. Since $a$ and $c$ are multiples of five, and $a$ is a multiple of three, it suffices to check that a three-jump has its initial offset not congruent to $-c\pmod3$ and a five-jump has its initial offset nonzero modulo five. The tables satisfy both checks by subtraction.

For $q=12$, $c$ is a multiple of twelve, and the singleton cases have $t\in\{1,5,7,11\}$, subject to $11\nmid c+t$. They use the following paths independent of the nonzero residue of $c$ modulo eleven:
\begin{center}\small
\begin{tabular}{cc l}\toprule
$t$&$z$&$P$\\\midrule
1&11&$(2,3,4,7,6,5,8,9,10,1)$\\
5&11&$(2,3,4,1,10,9,8,7,6,5)$\\
7&11&$(2,3,4,1,10,9,8,5,6,7)$\\
11&1&$(2,3,4,7,6,5,8,9,10,11)$\\\bottomrule
\end{tabular}
\end{center}
For a pair $c\equiv21\pmod{33}$ and $t\in\{5,7,11,13,17,19\}$; the remaining odd offsets are excluded by divisibility by three or eleven. Use $z=1$ and the following paths:
\begin{center}\small
\begin{tabular}{cl}\toprule
$t$&$P$ and $Q$\\\midrule
5&$(2,3,4,7,18,19,8,17,6,5)$\\
 &$(14,23,22,21,20,9,10,11,12,13,16,15)$\\
7&$(2,3,4,5,8,19,18,17,6,7)$\\
 &$(14,23,22,21,20,9,10,11,12,13,16,15)$\\
11&$(2,3,4,5,6,7,10,13,12,11)$\\
 &$(14,23,22,21,20,9,8,19,18,17,16,15)$\\
13&$(2,3,4,7,6,5,8,11,12,13)$\\
 &$(14,23,22,21,20,9,10,19,18,17,16,15)$\\
17&$(2,3,4,7,18,19,8,5,6,17)$\\
 &$(14,23,22,21,20,9,10,11,12,13,16,15)$\\
19&$(2,3,4,7,18,17,6,5,8,19)$\\
 &$(14,23,22,21,20,9,10,11,12,13,16,15)$\\\bottomrule
\end{tabular}
\end{center}
All short differences belong to $\{1,3,9,11\}$. The three- and nine-jumps start at offsets nonzero modulo three. For a singleton the only eleven-jump is $0,z$ when $z=11$, valid since $11\nmid c$ and $11\mid a$. In a pair every eleven-jump starts at an offset different from one modulo eleven. These verifications follow directly by subtraction; thus every short edge is coprime. In the two tables for pairs, the two paths have lengths exactly $q-2$ and $q$ and have distinct starts $2,q+2$, and in each singleton table $P$ has length $q-2$. Their listed offsets together with $0,z$ are all distinct and exhaust the remote region. The first path has $q$ vertices, and appending offsets $0,1$ to the remote path ending at $p$ gives it $q$ vertices. This accounts for both the first block and the chosen remote region. Every other bad block still has its own preceding good block, because a whole repair pair was removed whenever necessary. The remaining paths are the good-block paths and the disjoint ordinary pairs. This proves the required partition in all cases.
\end{proof}

\begin{theorem}[Preservation by nine- and eleven-edge pendant paths]\label{thm:nine-eleven-path-preservation}
For $q=10,12$, let $G_q$ be the rooted product of a graph $G$ of order $n\ge1$ with a path of order $q$ rooted at an endpoint. If $\tau^{(q)}(G)<\infty$, then $G_q$ is uniformly prime. More precisely, with $\pi(x)$ denoting the number of primes at most $x$,
\[
 \begin{aligned}
 \tau(G_{10})&\le2(\pi(10n)+1)\tau^{(10)}(G),\\
 \tau(G_{12})&\le2(\pi(12n)+9)\tau^{(12)}(G).
 \end{aligned}
\]
In particular both operations preserve uniform primality for arbitrary uniformly prime cores.
\end{theorem}
\begin{proof}
Orient an arbitrary length-$qn$ interval with its odd extreme first, negating labels if required. If $\gcd(a,q)=1$, use the affine transfer of Lemma~\ref{lem:affine-rooted-transfer} on the progression $a+qi$ and consecutive paths in the individual blocks. Otherwise $d\mid a$, where $d$ is the sole odd prime divisor of $q$ as in the preceding lemma. The progression $y_i=a+qi+2$ now starts at a unit modulo $q$. The same affine transfer assigns these labels to the core vertices with all core edges coprime. Apply Lemma~\ref{lem:ten-twelve-partitions} to attach the paths, changing the index-zero root only in the stated exceptional case. Its new label is coprime to all remaining roots, so every core edge remains valid. Removing the sign change if any yields a labeling of the original interval. The argument depends only on common prime divisors of distinct labels and remains valid under the signed orientation.

For the bound, a fixed relaxed core template and a fixed orientation determine one product template for each of the following cases: the unit start; each of the $s-1$ nonzero classes of $a\bmod s$ when $d\mid a$; the all-primes-divide case; and each possible least missing odd prime $p<qn$ when $ds\mid a$. The repair locations and all rows above are determined by that case and $n$, and the changed index-zero root is assigned to the same vertex as before. For $q=10$ the last class of choices excludes $2,3,5$, giving at most $\pi(10n)-3$ choices, and $1+(3-1)+1+\pi(10n)-3=\pi(10n)+1$. For $q=12$ it excludes $2,3,11$, giving at most $\pi(12n)-3$ choices, and $1+(11-1)+1+\pi(12n)-3=\pi(12n)+9$. The two orientations and the relaxed template cover give the claimed inequalities. All auxiliary edges are in pendant paths and no new cycle occurs.
\end{proof}

\begin{corollary}[All common pendant lengths up to twelve]\label{cor:common-length-twelve}
For every uniformly prime graph, attaching a path of common length $\ell$ at every vertex preserves uniform primality if $1\le\ell\le12$, if $\ell$ is even, or if $\ell=2^h-1$ for some $h\ge1$.
\end{corollary}
\begin{proof}
Combine Theorems~\ref{thm:common-path-preservation}, \ref{thm:five-path-preservation} and \ref{thm:nine-eleven-path-preservation}. The first positive length not covered by these three theorems is thirteen; the further range is treated in Corollary~\ref{cor:common-length-thirtytwo}.
\end{proof}

\subsection{Repairable even path blocks and a degree--bandwidth theorem}

The exceptional initial block is the principal obstacle to extending the affine common-root construction to arbitrary even block orders. For interior exceptional blocks, a pair exchange can be made on both Hamiltonian cycles, so that it preserves a large domain of possible root positions on each side. This also removes the need for equal block sizes.

\begin{lemma}[Cycle repair with two movable roots]\label{lem:even-block-cycle-repair}
Let $u,v$ be even integers at least ten, and put $m=\min(u,v)$, $M=\max(u,v)$. Suppose $Q_{m-4}>M$. Let $z$ be odd with $Q_v\mid z$. On the adjacent intervals $[z-u,z-1]$ and $[z,z+v-1]$, exchange the pair $z-3,z-2$ for the pair $z,z+1$. Each of the two resulting sets of respective orders $u,v$ has a coprime Hamiltonian cycle. In particular each accepts any specified root in its original interval at distance at least three from both endpoints, and these roots can be chosen independently.
\end{lemma}
\begin{proof}
Since $Q_{m-4}\mid z$, neither endpoint of $[z-u,z-5]$ or $[z+2,z+v-1]$ is divisible by $Q_{m-4}$: their nonzero offsets from $z$ have magnitudes at most $M<Q_{m-4}$. These two even intervals have lengths $u-4$ and $v-2$, respectively, both at least $m-4$. Their defining primorials are divisible by $Q_{m-4}$, so Theorem~\ref{thm:special-even-cycle} supplies cycles with both boundary edges. In the first cycle replace the last boundary edge by the path
\[
 z-5,\ z-4,\ z-1,\ z,\ z+1,\ z-6.
\]
Its only nonunit differences are three and seven, coprime at their incident labels because $3,7\mid z$ and the corresponding offsets are units modulo three and seven. This adds exactly $z-4,z-1,z,z+1$ to the initial cycle. In the second cycle replace the first boundary edge by
\[
 z+2,\ z-3,\ z-2,\ z+3.
\]
Both nonunit differences are five, and $5\mid z$, so these edges too are coprime. The modified sets partition the two original intervals, have the claimed orders, and contain every position of their own original interval at distance at least three from both endpoints. Opening each cycle at any root in its own retained domain supplies the two paths. All assertions remain true after signed reflection of the ambient label interval.
\end{proof}

\begin{lemma}[Independent root domains for comparable even orders]\label{lem:even-block-root-domains}
Suppose an interval is partitioned into consecutive blocks $I_i=[a_i,a_i+L_i-1]$, $0\le i<n$, with odd initial label and even orders $m\le L_i\le M$, $m\ge10$, $Q_{m-4}>M$ and $Q_m>2M$. Write
\[
 J_i=[a_i+3,a_i+L_i-4].
\]
Assign odd roots in all $J_i$, except that when $Q_{L_0}\mid a_0$ assign an even root in $J_0$. For every choice of roots of the indicated parities, there is a partition of the full interval into coprime paths of the respective orders $L_i$ starting at those roots.
\end{lemma}
\begin{proof}
All starts $a_i$ are odd. Call a block exceptional if one of its endpoints is divisible by $Q_{L_i}$. Every exceptional endpoint is a multiple of $Q_m$, so no block has two exceptional endpoints and no adjacent blocks are both exceptional, since any two distinct endpoints of adjacent blocks differ by at most $2M-1$. For every exceptional odd initial label of a nonfirst block, apply Lemma~\ref{lem:even-block-cycle-repair} to it and the preceding block. These pairs are disjoint; their preceding blocks are nonexceptional. The roots in their central domains are retained. All unrepaired nonexceptional blocks have Hamiltonian cycles by Theorem~\ref{thm:interval-hamiltonicity}, which may be opened at their specified roots.

An unrepaired exceptional block has either an even exceptional upper endpoint or an odd exceptional start in the first block. Its prescribed root has parity opposite to the exceptional endpoint and is at distance at least three from that endpoint. Normalize by distance from that endpoint and apply Lemma~\ref{lem:normalized-mixed-path}: the relevant starting offset is odd and at least three, and the endpoint is divisible by all the odd primes below the block order. The resulting alternating path uses the entire block. Its translation back is coprime since every possible common odd prime divides the difference of the offsets and hence also divides the exceptional endpoint. This treats every block, with no compatibility conditions between choices of roots, except their indicated parities.
\end{proof}

\begin{theorem}[Polynomial thresholds for comparable odd pendant lengths]\label{thm:even-path-corona-bandwidth}
Fix $R\ge1$ and $0<\varepsilon<1$. Let $G$ be any finite graph of order $n\ge1$, with maximum degree $\Delta$, and an ordering in which the endpoints of every edge differ by at most $b$ positions. Put $D=\Delta+1$. At its $i$th vertex attach a pendant path of positive odd length $L_i-1$, so the $L_i$ are even. There exists $C_{R,\varepsilon}$ such that if
\[
 \max_i L_i\le Rm,\qquad m=\min_i L_i\ge C_{R,\varepsilon}\left[D^{2+\varepsilon}+D\log(b+2)\log\bigl(2+D\log(b+2)\bigr)\right],
\]
then the resulting graph is uniformly prime. The core itself need not be uniformly prime. The constant is independent of $n$ and of the particular length profile.
\end{theorem}
\begin{proof}
Orient any interval of $N=\sum_i L_i$ consecutive labels with its odd extreme first, by signed reflection if necessary. Partition it into blocks of the prescribed orders in the core ordering. For sufficiently large $m$ depending only on $R$, both primorial hypotheses in Lemma~\ref{lem:even-block-root-domains} hold, by~\eqref{eq:tadpole-primorial}. It remains to select graph-constrained representatives of the indicated parities in the central intervals $J_i$. We adapt the proof of Theorem~\ref{thm:graph-block-selection}, allowing the single possible even root.

Choose $0<\sigma<1/2$ such that $(2+\varepsilon)(1/2-\sigma)>1$ and put $y=m^{1/2-\sigma}$. For each domain take its labels of the specified parity avoiding all odd primes at most $y$. The linear sieve Lemma~\ref{lem:interval-linear-sieve} supplies $\gg_{R,\sigma}m/\log m$ candidates in every domain, uniformly in the start. Indeed for odd labels use the reduced class one modulo two, and for even labels one may restrict to twice the $y$-rough labels in the interval of half-labels. The central intervals and their half-label intervals have lengths bounded below by a positive constant times $m$, so the sieve with margin $\sigma/2$ applies for sufficiently large $m$. On a signed interval apply the sieve to the absolute values. There is at most one even-root domain, so no pair of distinct selected roots can have a common factor two.

Select a representative independently and uniformly from each candidate set. For a given core edge, a common odd prime must exceed $y$ and be less than $(b+1)Rm$, because it divides the nonzero difference of the labels in the two blocks. For $y<p\le Rm$, a block contains at most $Rm/p+1\le2Rm/p$ multiples; independence and the candidate count bound the total contribution of these primes by $O_{R,\sigma}((\log m)^2/y)$. For $p>Rm$ each block has at most one multiple. Between the two blocks the set of possible positive differences has at most $2Rm-1$ elements, each less than $(b+1)Rm$; each difference has at most $\log((b+1)Rm)/\log(Rm)$ distinct prime factors exceeding $Rm$. Thus the union bound over these large primes gives an additional $O_{R,\sigma}(\log m\,\log((b+1)m)/m)$. In particular the probability of failure on an edge is at most
\[
 C'_{R,\sigma}\left(\frac{(\log m)^2}{m^{1/2-\sigma}}+\frac{\log m\,\log((b+1)m)}{m}\right).
\]
Each edge event involves only the representatives of its two endpoints and is independent of the collection of events on edges disjoint from it. Its dependency degree is at most $2\Delta-2$ when there is an edge. The numerical estimate in Theorem~\ref{thm:graph-block-selection} shows that under the displayed lower bound for $m$, the last probability is at most $1/(2eD)$, by enlarging $C_{R,\varepsilon}$. For clarity, the contribution of $(\log m)^2/m^{1/2-\sigma}$ times $D$ tends uniformly to zero as the multiplying constant grows, by the choice of $\sigma$ and $m\ge C D^{2+\varepsilon}$. The contribution of $D(\log m)^2/m$ is no larger. Writing $T=D\log(b+2)$ gives $D\log m\log(b+1)/m\le T\log m/m=O((1+\log C)/C)$ from $m\ge CT\log(2+T)$. This proves the required smallness. The symmetric Lov\'asz local lemma supplies a choice with no bad edge event. For an edgeless core simply choose representatives independently from the nonempty sets.

Finally apply Lemma~\ref{lem:even-block-root-domains} to these representatives and assign its paths to the rooted factors of the core. Every label is used exactly once; all core edges are coprime by construction and each added path has the required order. Undo a sign change if used. Since the interval was arbitrary, uniform primality follows.
\end{proof}

\begin{corollary}[Order and bandwidth consequences]\label{cor:even-path-corona-poly}
Fix $R\ge1$ and $\varepsilon>0$. Comparable positive odd pendant lengths at all vertices of an arbitrary $n$-vertex core give uniform primality as soon as the smallest attached path order is at least $C_{R,\varepsilon}n^{2+\varepsilon}$. For bounded maximum degree the sufficient bound is $O_{R,\Delta}(\log(n+2)\log\log(n+3))$, and for bounded maximum degree and bounded bandwidth it is a constant independent of $n$. In particular these statements hold for common pendant lengths $2p-1$ with $p$ an odd prime, and require no primality of the half-order.
\end{corollary}
\begin{proof}
Use $D\le n$, $b\le n-1$ and the preceding theorem, decreasing $\varepsilon$ to a number less than one if necessary. The term $n\log(n+1)\log(2+n\log(n+1))$ is $O_\varepsilon(n^{2+\varepsilon})$. For bounded degree fix, for example, $\varepsilon=1/2$ and substitute the bound on $b$; for bounded bandwidth both quantities are bounded. This gives the all-even block case of Theorem~\ref{thm:comparable-path-coronas}, with additional degree--bandwidth control. The mixed-parity case is developed below.
\end{proof}

\begin{theorem}[Exponential coverage in the block order for relaxed cores]\label{thm:even-path-affine-coverage}
Let $q\ge10$ be even and let $G$ be a graph of order $n\ge1$ with $\tau^{(q)}(G)<\infty$. Let $G_q$ denote the rooted product with endpoint-rooted paths of order $q$. Orient any length-$qn$ interval with its odd extreme first and denote its signed starting label by $a$. The graph $G_q$ has a coprime labeling on this interval whenever either $Q_q\nmid a$ or $Q_{qn}\mid a$. Hence the fraction of starting residues modulo $\prod_{p<qn}p$ outside these two conditions is exactly
\[
 \frac{1}{Q_q}-\frac{1}{Q_{qn}}.
\]
In particular the fraction of failed starts is at most $1/Q_q=\exp(-(1+o(1))q)$ as $q\to\infty$, uniformly in $n$. The result applies to every uniformly prime core; it need not give uniform primality at a fixed block order.
\end{theorem}
\begin{proof}
If $q$ is a power of two, every oriented start is a unit modulo $q$ and the consecutive-block construction already works. For any even $q\ge10$, the number of units modulo $q$ is at least four. Indeed if the totient were at most two then every prime factor would be two or three and its prime-power totient would divide two; the even possibilities are only $2,4,6$. Among the even offsets $0,2,\ldots,q-2$ there are exactly $\varphi(q)$ giving a unit $a+r\pmod q$. Exclude offsets $0,2,q-2$; some remaining offset $r$ lies in $[3,q-4]$. Lemma~\ref{lem:affine-rooted-transfer} therefore supplies core labels $a+r+qi$ with coprime edge pairs. For every even $q\ge10$ one has $Q_{q-4}>q$ and $Q_q>2q$ (directly for $10,12,14$, then by~\eqref{eq:tadpole-primorial}), so the root-domain lemma applies.

If $Q_q\nmid a$, all indicated roots in the blocks are odd, and the lemma completes the affine labeling. In the other specified case $Q_{qn}\mid a$, it suffices to consider $q$ with an odd prime divisor $d$. Replace the first root $a+r$ by $a+d$ and label its own path by the normalized mixed path of Lemma~\ref{lem:normalized-mixed-path} with initial offset $d$. This is an even root at distance at least three from the exceptional endpoint; the lemma accepts it even if it is outside $J_0$. No later repaired pair uses the first block, as explained in the root-domain lemma. Any prime common to this changed root and one of the other affine roots must be less than $qn$, cannot be two, and divides $a$ by hypothesis. It would then have to be $d$, which is impossible since the other roots are units modulo $q$. Thus the replacement preserves every core edge. All remaining blocks are completed as before.

For odd-oriented starts the two arithmetic conditions fail precisely when $Q_q\mid a$ but $Q_{qn}\nmid a$. Both primorials divide the odd part of the stated period and $Q_q\mid Q_{qn}$. Signed reflection is a bijection from even-start classes to odd-oriented start classes, so the same excluded proportion holds before orientation. The prime number theorem gives $\log Q_q\sim q$. This proves the assertion. It improves the coverage estimate in Corollary~\ref{cor:common-path-dense-starts} in the growing-block regime; for fixed $q$ the earlier asymptotic-in-$n$ estimate may be smaller. Neither resolves all starts in the remaining class.
\end{proof}

\subsection{A finite local criterion for all-start preservation}

The remote-prime argument admits a uniform reduction to one type of single-block certificate. In particular no separate tables for the two-block repairs are needed for different block orders. This reduction works independently of the order and structure of the core.

\begin{theorem}[Local criterion for common odd pendant lengths]\label{thm:common-odd-local-criterion}
Let $q\ge10$ be even and not a power of two. Let $S$ be a set of odd primes less than $q$, and write $M=\prod_{s\in S}s$. Suppose the following two local conditions hold.
\begin{enumerate}
\item For each odd prime $j<q$ not dividing $q$, there is a coprime alternating-parity path on $[2,q-1]$ from $2$ to $j$.
\item For every $c_0\in[0,M-1]$ divisible by $\gcd(q,M)$ and every odd $t\in[1,q-1]$ with $\gcd(c_0+t,M)=1$, use the following auxiliary indices: $j_0=0$ if $c_0\ne0$, and each odd prime $j_0<q$ outside $S$ not dividing $q$ if $c_0=0$. For each such triple $(c_0,j_0,t)$ there is an odd $v\in[1,q-1]$, $v\ne t$, with
\[
 v=1,\quad\text{or}\quad v\in S,\ v\nmid c_0,\quad\text{or}\quad v=j_0\ne0,
\]
and a path $P$ through $[0,q-1]\setminus\{0,v\}$ from $2$ to $t$. Its successive differences are odd and have all prime divisors in $S$; for each such divisor $s$ of a difference with endpoint $u$, one has $s\nmid c_0+u$.
\end{enumerate}
Then the rooted product $G_q$ of any graph $G$ of order $n\ge1$ with endpoint-rooted paths of order $q$ is uniformly prime whenever $\tau^{(q)}(G)<\infty$. In addition,
\[
 \tau(G_q)\le 2qQ_{2q}\bigl(\pi(qn)+2\bigr)\tau^{(q)}(G).
\]
\end{theorem}
\begin{proof}
Orient an interval of length $N=qn$ with its odd extreme first and use signed labels $[a,a+N-1]$ as in Theorem~\ref{thm:even-path-affine-coverage}. That theorem already treats $Q_q\nmid a$ and $Q_N\mid a$. For the remaining case let $p<N$ be the least odd prime not dividing $a$. Then $p>q$, and we prescribe the odd root labels $y_i=a+qi+2$, $0\le i<n$. They form a reduced progression modulo $q$ since $Q_q\mid a$. By Lemma~\ref{lem:affine-rooted-transfer} (the same congruence argument for signed starts), the relaxed core has a coprime labeling on this progression.

Use offsets from $a$. Since $q$ has an odd prime divisor, the upper endpoint of any block is not divisible by $Q_q$ (it is minus one modulo that prime). Call a block exceptional when $Q_q$ divides its beginning. For every exceptional block other than the first, use the preceding block as its repair partner. Indeed $Q_q>2q$ and $Q_{q-4}>q$, as used in Theorem~\ref{thm:even-path-affine-coverage}, so these pairs are disjoint and the initial block is not used in any such pair. Apply the cycle construction of Lemma~\ref{lem:even-block-cycle-repair}: in a pair with exceptional beginning $z$ the exchanged offsets are $z-3,z-2$ and $z,z+1$ in actual labels. The prescribed roots are at offset two in their original blocks and are retained by the exchange (even though this particular offset lies just outside the central interval in the statement of the lemma). Both cycles can therefore be opened at their roots. Nonexceptional unpaired blocks have Hamiltonian cycles by Theorem~\ref{thm:interval-hamiltonicity}. We temporarily set aside these completions for the initial block and the whole remote region containing offset $p$, where the remote region is either one unpaired block or one whole repair pair. Write $c$ for its starting offset and $t=p-c$. We have $c\ge q$, $c<p$, $q\mid c$, and $Q_q\nmid c$; the last condition holds also for a repair pair because its second block is exceptional.

We construct a path starting at offset two in the initial block, using $[2,q-1]$ followed by two borrowed offsets $c,c+v$. In the remote region we construct a short path $P$ of order $q-2$, rooted at a prescribed root and ending at $p$ (in absolute offsets), and, if the region is a pair, another path $P'$ of order $q$ rooted at the other root. Together they exhaust the remote offsets except $c,c+v$. Appending the offsets $0,1$ to $P$ makes it a path of order $q$ because $p\nmid a$. The initial path and the new remote paths will then use each label exactly once. Here are the choices in both cases.

If the remote region is a singleton, let $c_0=c\bmod M$. Since $p$ is prime and $p>q$, $\gcd(c_0+t,M)=1$. If $c_0=0$, choose an odd prime $j_0<q$ not dividing $c$; it exists since $Q_q\nmid c$, and it is outside $S$ and does not divide $q$. If $c_0\ne0$ use $j_0=0$. Condition 2 supplies $v$ and $P$ relative to $c$, so the borrowed pair has valid join: $\gcd(c,v)=1$ and $0<v<q<p$. All the local edges of $P$ translate to coprime actual labels because $Q_q\mid a$ and their prime factors are in $S$; their alternating offset parities also exclude two.

If the remote region is a pair, then $c+q$ is divisible by $Q_q$. Since $p=c+t$, where $t$ is odd in $[1,2q-1]$, the integer $t-q$ is relatively prime to $Q_q$ and has absolute value less than $q$. It follows that $t=q-1$ or $t=q+1$. In both cases take $v=1$. Relative to $c$ the short paths are respectively
\[
 (2,3,\ldots,q-4,q+1,q,q-1),\qquad
 (2,3,\ldots,q-4,q-1,q,q+1).
\]
Their only nonunit jumps have differences five and three, respectively, and their incident offsets relative to $c+q$ are $-4,1$ and $-4,-1$. The label $z=a+c+q$ is divisible by both three and five. For the second root use the cycle on the interval $[z+2,z+q-1]$ with the pair $z-3,z-2$ inserted in its first boundary edge, as in Lemma~\ref{lem:even-block-cycle-repair}. The cycle exists by Theorem~\ref{thm:special-even-cycle}, since $Q_{q-2}>q-1$ and $Q_{q-2}\mid z$; the two joins have difference five. Open it at $z+2$. The two resulting paths have orders $q-2,q$, respectively, and use all the remote labels except offsets $c,c+1$. This proves the pair construction with no finite certificate.

Finally, choose an odd prime $j<q$ not dividing $c$, possible since $Q_q\nmid c$; it does not divide $q$. Condition 1 gives the initial path on $[2,q-1]$ from two to $j$. All its edges are coprime after translation by $a$ since every odd prime below $q$ divides $a$ and the path alternates. Append $c,c+v$. The long jump $j,c$ has positive difference $c-j<p$, and $\gcd(j,c)=1$; every possible common odd prime must divide $a$ by minimality of $p$ and then divide both offsets, a contradiction. The pair $c,c+v$ has opposite offset parities and is coprime after translation by $a$: for $v=1$ this is consecutive, and otherwise $v<q$ is a prime not dividing $c$. This completes the initial path. The short remote path ends at $p$ after adding $c$ to its relative offsets, so its last two added offsets $0,1$ work as above. All other blocks or repair pairs still use their original rooted completions; none intersects the chosen remote region or initial block. The root labels remain precisely the progression $y_i$, hence every core edge is preserved.

For the template bound, fix a relaxed core template and one signed orientation. The case of Theorem~\ref{thm:even-path-affine-coverage} can be distinguished by a nonexceptional start or an all-primes-divide start, and in the remaining case by the least missing odd prime $p<N$. Thus there are at most $\pi(N)+2$ choices. For the first two cases all local choices of root offsets, exceptional blocks and path permutations can be fixed by $a\bmod qQ_{2q}$: the two-block repairs and ordinary path labelings involve only differences less than $2q$, with parity fixed by orientation. For the all-primes-divide case the changed root is prescribed by a fixed odd prime divisor of $q$. The remaining case also has a fixed local construction for each such residue and $p$, using the certificate rows and fixed choices of local cycles. Combining these choices with both orientations and all relaxed core templates gives the bound. No new cycle outside the core is introduced.
\end{proof}

\begin{corollary}[All common pendant lengths up to thirty-two]\label{cor:common-length-thirtytwo}
For any uniformly prime graph, the operation of adjoining a path of common positive length $\ell$ to every vertex preserves uniform primality if $\ell\le32$, if $\ell$ is even, or if $\ell=2^h-1$ with $h\ge1$. More generally, for each of the new block orders
\[
 q\in\{14,18,20,22,24,26,28,30\}
\]
finite $\tau^{(q)}(G)$ suffices, with the template bound of Theorem~\ref{thm:common-odd-local-criterion}.
\end{corollary}
\begin{proof}
The following table lists finite certificates for the two conditions of Theorem~\ref{thm:common-odd-local-criterion}. The first-path and singleton counts are the exact numbers of keys prescribed there.
\begin{center}
\begin{tabular}{r l r r}\toprule
$q$ & $S$ & First paths & Singleton rows\\\midrule
14 & $3,5,7$ &4&51\\
18 & $3,5$ &5&39\\
20 & $3,5$ &6&40\\
22 & $3,5,7,11$ &6&488\\
24 & $3,5$ &7&67\\
26 & $3,5,7,11,13$ &7&5768\\
28 & $3,5,7$ &7&120\\
30 & $3,5$ &7&56\\\bottomrule
\end{tabular}
\end{center}
The file \texttt{anc/rooted\_paths/common\_odd\_295.json} gives all $49$ first paths and $6629$ singleton rows. The independent verifier \texttt{verify\_common\_odd\_295.py} enumerates the necessary keys directly from the stated conditions; checks equality with the supplied key sets, the permitted hole $v$, exact permutations and endpoints, alternating parities, every prime factor of a path difference, and the corresponding residue exclusions; and verifies the first-path coprimality directly. It neither searches for paths nor assumes that the search exhausted its state space. The double-block construction and all unbounded orders of the core are proved symbolically in the theorem. Combining with Corollary~\ref{cor:common-length-twelve} and the power-of-two block orders gives the advertised range (including length $31$ at block order $32$).
\end{proof}

The first length outside this initial range is $33$. The following periodic construction extends the result to unbounded common lengths without requiring the same single-block path criterion in every case.

\subsection{Periodic local states and infinitely many common odd lengths}

Changing the common root offset removes the unbounded deleted-position problem in the exceptional initial block. A periodic path automaton then covers every even block order divisible by three or five. The verification is a finite-state closure proof, not a census up to a maximum block order.

\begin{lemma}[Periodic paths with differences one, three and five]\label{lem:common-path-periodic}
Let $q\ge10$ be even with $\gcd(q,15)>1$, and let $c$ be a residue modulo $15$ divisible by $\gcd(q,15)$. In the graph on offsets with allowed edges
\[
 |x-y|\in\{1,3,5\},\qquad \gcd(c+x,|x-y|)=1,
\]
the following paths exist:
\begin{enumerate}
\item For $c=0$, a Hamiltonian path of $[2,q-1]$ from $2$ to every odd $j\in[3,q-1]$.
\item A Hamiltonian path of $[2,q-1]$ from $2$ to every odd $t\in[3,q-1]$ with $\gcd(c+t,15)=1$.
\item If $c\ne0\pmod{15}$ and $\gcd(c+1,15)=1$, let $v$ be the unique prime in $\{3,5\}$ not dividing $c$. There is a Hamiltonian path of $[1,q-1]\setminus\{v\}$ from $2$ to $1$.
\item For $c=0$, a Hamiltonian path of $[4,q-1]$ from $4$ to every odd $j\in[7,q-1]$ with $\gcd(j,15)=1$.
\end{enumerate}
All successive offsets have opposite parity.
\end{lemma}
\begin{proof}
We give the exact recurrence and its closure bounds. Process offsets in increasing order, choosing at the insertion of each offset all its edges to earlier offsets. The graph has bandwidth at most five. A retained state records the last five positions, each with its remaining degree requirement in $\{0,1,2\}$ (or an absent-position mark), and their partition into components of the chosen edges. Components are named canonically in order of first occurrence in the state. Initially all five positions are absent. A prescribed terminal has required degree one, an ordinary vertex degree two, and a deleted position is absent.

For a new included position $i$ of required degree $d$, take any subset of eligible earlier positions: each must have positive remaining degree, distance $s\in\{1,3,5\}$ from $i$, and $\gcd(c+i,s)=1$. Take at most $d$ positions, requiring distinct component names. Decrease their remaining degrees by one, assign the new position degree remainder $d$ minus the subset size, and merge their components with its component. A deletion simply appends an absent position. Discard the oldest of the six positions. Reject if it has positive remaining degree. If its component disappears, reject unless no other component remains; in that case record a completed state, which can be followed only by absent positions. Renumber the retained components canonically. At the end accept a completed state or a state with one component and all remaining degrees zero.

The recurrence is exact. Each edge is processed at its larger endpoint, with both degree requirements respected; distinct components exclude cycles. No future edge reaches a position that has left the window, and a component with no retained position cannot be joined later. Conversely every Hamiltonian path satisfies these tests. The final degrees and connectedness are exactly the prescribed Hamiltonian-path condition.

For fixed $c$ the transitions have period $15$ in $i$. Whether the interval may finish at $q=i$ depends on $i\bmod30$ and $i\ge10$. Use the deterministic state-set key
\[
 (i\bmod30,\ \min(i,10),\ \mathcal S_i),
\]
where $\mathcal S_i$ is the set of all retained states just before offset $i$. For a variable terminal, insert the fixed initial terminal and iterate with ordinary degree two, testing a degree-one transition at every eligible $i$. At each such transition follow the resulting state set by ordinary degree-two transitions, testing acceptance whenever the block order $q$ is eligible (even, at least ten, with $\gcd(q,15)>1$ and $\gcd(q,15)\mid c$). Stop each deterministic iteration at an exact repeated key. The terminal eligibility in assertions 1, 2 and 4 depends only on the key; for assertion 3 the omitted position $v$ is fixed and only the iteration after it is needed. Thus a repetition of a tail key proves closure for every further length; a repetition of a prefix key covers all further terminal choices and their possible tails.

The exact recurrence gives the following counts. Prefix keys are the distinct keys of the prefix iterations; terminal choices are the eligible degree-one transitions tested; tail keys are the sums of the distinct keys in the corresponding tail iterations (including the fixed-hole iterations in assertion 3).
\begin{center}\small
\begin{tabular}{lrrrr}\toprule
Assertion & Prefix keys & Terminal choices & Tail keys & Eligible final tests\\\midrule
1 &42&21&770&177\\
2 &276&75&2741&343\\
3 &--&--&162&18\\
4 &42&11&399&91\\\bottomrule
\end{tabular}
\end{center}
The second row sums $c=0,3,5,6,9,10,12$. The third row consists of $(c,v)=(3,5),\allowbreak (6,5),\allowbreak (10,3),\allowbreak (12,5)$. For this row, the other eligible nonzero residues do not have $\gcd(c+1,15)=1$. Every eligible final test accepts. The longest individual iteration has 45 distinct keys. The standalone verifier \texttt{anc/rooted\_paths/\allowbreak verify\_common\_path\_periodic.py} implements exactly the stated recurrence and checks repetition and acceptance without imposing any maximum block order. The repeated states certify all lengths and terminal positions beyond those encountered before closure.
\end{proof}

\begin{theorem}[Common path preservation on two infinite progressions]\label{thm:common-path-three-five}
Let $q\ge6$ be even with $3\mid q$ or $5\mid q$. For every graph $G$ with $\tau^{(q)}(G)<\infty$, adjoining a path of length $q-1$ at each vertex produces a uniformly prime graph $G_q$. In particular, this operation preserves uniform primality for arbitrary uniformly prime cores at all lengths
\[
 \ell\equiv5\pmod6\quad\text{or}\quad\ell\equiv9\pmod{10}.
\]
For $q\ge10$, with $n=|V(G)|$, the template bound
\[
 \tau(G_q)\le2qQ_{2q}\bigl(\pi(qn)+2\bigr)\tau^{(q)}(G)
\]
also holds.
\end{theorem}
\begin{proof}
For $q=6$ use Theorem~\ref{thm:five-path-preservation}. Assume $q\ge10$, put $N=qn$, and orient an interval of order $N$ with its odd extreme $a$ first by signed reflection. The cases $Q_q\nmid a$ and $Q_N\mid a$ are covered by Theorem~\ref{thm:even-path-affine-coverage}. Otherwise let $p<N$ be the least odd prime not dividing $a$, so $p>q$. All positions below are offsets from $a$.

Use the decomposition of the path blocks in the proof of Theorem~\ref{thm:common-odd-local-criterion}: block zero is initial, exceptional noninitial blocks are paired with their preceding blocks, and all other blocks are singletons. The remote region containing offset $p$ is either a singleton or a pair; it has starting offset $c$ with $q\mid c$, $q\le c<p$, $Q_q\nmid c$, and $p=c+t$. These choices depend on the block residues and $p$, not on the labeling of the core. Since $Q_q\mid a$ and both two and four are powers of two, either progression $a+qi+2$ or $a+qi+4$ is reduced modulo $q$.

Except in the case specified below use common root offset two. For a remote pair, the symbolic double-block construction of Theorem~\ref{thm:common-odd-local-criterion} applies unchanged. The required first-block paths to an odd prime $j<q$ are supplied by assertion 1 of Lemma~\ref{lem:common-path-periodic}; their differences have prime support in $\{3,5\}$ and $Q_q\mid a$.

For a remote singleton with $t\ne1$, borrow the offsets $0,1$ relative to $c$. Since $p=c+t$ is prime and exceeds $q$, $\gcd(c+t,15)=1$; also $\gcd(q,15)\mid c$. Assertion 2 supplies the short path through $[2,q-1]$ from two to $t$, valid translated by $a+c$ since $3,5\mid a$. For a singleton with $t=1$ but $c\not\equiv0\pmod{15}$ use assertion 3, borrowing the pair $0,v$ relative to $c$. Its difference $v$ is coprime since $v\nmid c$ and $v\mid a$. In both cases the first-block path to an odd prime $j<q$ not dividing $c$ and the long joins are as in Theorem~\ref{thm:common-odd-local-criterion}: the initial path visits $[2,q-1]$, then $c,c+v$ (where $v=1$ in the first case), and the short remote path ends at $p$ and is followed by offsets $0,1$. The jump from $j$ to $c$ has difference less than $p$ and relatively prime offsets, so no common odd prime can occur by minimality of $p$. The jump from $p$ to $0$ is coprime by definition of $p$.

It remains to treat a remote singleton with $t=1$ and $15\mid c$. Here $p=c+1$. Use common root offset four instead. Keep the ordinary and paired block cycles of the local criterion, opening them at offset four in their own blocks. Both roots of each repair pair are retained, as the two exchanged pairs have offsets $q-3,q-2$ and $0,1$, and $q\ge10$. The initial block and the remote singleton are not in any repair pair.

Choose an odd prime $j<q$ not dividing $c$, which exists because $Q_q\nmid c$. It satisfies $j\ge7$, since $15\mid c$. Instead of borrowing $c,c+v$, borrow $c+2,c+3$. The initial path is
\[
 (4,5,\ldots,q-1,2,3,c+2,c+3).
\]
The nonunit jump from $q-1$ to $2$ has relatively prime offsets and difference $q-3<p$. The jump from $3$ to $c+2$ has difference $c-1<p$ and relatively prime offsets since $3\mid c$. Both are coprime because all odd primes below $p$ divide $a$. All other edges are consecutive. For the remote path use assertion 4 on $[4,q-1]$, translated by $c$, from $c+4$ to $c+j$. Its jumps are valid since $15\mid a+c$. Append in order
\[
 c,\quad c+1=p,\quad 0,\quad 1 .
\]
The first appended edge has prime difference $j$, dividing $a$ but not $c$; the edge from $p$ to $0$ has prime difference $p$, not dividing $a$. The other appended edges are consecutive. Each path has $q$ labels and its intended root at offset four, and together they partition precisely the initial and remote blocks.

In all cases affine transfer labels the core on the chosen reduced progression, with all its edges preserved. The block paths cover the remaining vertices bijectively. Undoing signed reflection proves uniform primality. For the template bound, the residue modulo $qQ_{2q}$, the least missing prime $p$ (or the two cases of the coverage theorem), the orientation and the chosen relaxed core template determine the construction after fixing deterministic local path choices. In particular the choice between offsets two and four is determined by these data. The counting argument of Theorem~\ref{thm:common-odd-local-criterion} gives the displayed bound.
\end{proof}

\begin{corollary}[A positive-density family of additional pendant lengths]\label{cor:common-path-density-lengths}
The set of common positive pendant lengths for which preservation of uniform primality is established has lower natural density at least $11/15$.
\end{corollary}
\begin{proof}
Combine Theorem~\ref{thm:common-path-three-five} with the even lengths of Theorem~\ref{thm:common-path-preservation}. The two odd progressions have densities $1/6$ and $1/10$, with intersection the class $29\bmod30$ of density $1/30$. The union with the even lengths has density $1/2+1/6+1/10-1/30=11/15$.
\end{proof}

The finite results and power-of-two constructions also cover additional lengths. For orders coprime to $15$ the previous bounded-jump graph can have an extreme label divisible by both three and five. The following endpoint repair overcomes that limitation and completes the common-path theorem.

\subsection{Prime-divisor endpoint repair and all common pendant lengths}

The remaining obstruction to the periodic local construction is an upper endpoint divisible by both three and five. It can be included using a jump whose difference is an odd prime divisor of the block order. Crucially, the interior path need only contain a specified short edge, so the unbounded prime divisor does not increase the width of the state verification.

\begin{lemma}[Local paths with prime-divisor repair]\label{lem:common-path-endpoint-repair}
Let $q$ be even and coprime to $15$. Suppose that either $7\mid q$, in which case put $d=7$, or that an odd prime $d\ge11$ divides $q$. Let $c$ be any integer divisible by $d$. Use the graph on offsets with edges
\[
 |x-y|\in\{1,3,5,d\},\qquad \gcd(c+x,|x-y|)=1.
\]
The following path profiles are available, with all displayed intervals included exactly and with the two listed endpoints prescribed.
\begin{center}\small
\begin{tabular}{cllll}\toprule
Profile & Condition & Offset set & Endpoints & Further condition\\\midrule
A & $c\equiv0\pmod{15}$ & $[2,q-1]$ & $2,j$ & $j<q$ odd prime\\
B & arbitrary $c$ & $[2,q-1]$ & $2,t$ & $t\ge3$ odd, $\gcd(c+t,15)=1$\\
C & $c\not\equiv0\pmod{15}$ & $[1,q-1]\setminus\{v\}$ & $2,1$ & $\gcd(c+1,15)=1$\\
D & $c\equiv0\pmod{15}$ & $[4,q-1]$ & $4,j$ & $7\le j<q$ odd prime\\\bottomrule
\end{tabular}
\end{center}
Here $t<q$, and in profile C take $v=5$ if $5\nmid c$, otherwise $v=3$. For $d\ge11$ the sole excluded case in B is $c\equiv13\pmod{15}$, $t=3$. In that case the following additional profiles, stated for $d\ge11$, are available:
\[
\begin{array}{cllll}
\mathrm E & c\equiv0\pmod{15}& [2,q-1]&4,d;\\
\mathrm F & c\equiv13\pmod{15}& [0,q-1]\setminus\{1,2\}&4,3 .
\end{array}
\]
Every path alternates in offset parity.
\end{lemma}

\begin{proof}
We use the exact degree-and-component state recurrence of Lemma~\ref{lem:common-path-periodic}. For clarity, we describe its additional edge constraints, the finite closure tests, and then the symbolic large-prime insertion.

\emph{Block orders divisible by seven.}
Use width seven. At positions $i\le12$ allow differences $1,3,5,7$, checking the actual residue $c+i$ modulo $105$. At subsequent positions use just $1,3,5$, except at the final position $i=q-1$ where a difference of seven is also allowed. This last edge is automatically coprime because $7\mid c,q$. Take $c=0,7,\ldots,98$ modulo $105$ in the appropriate profiles. In A it suffices to take $c=0$, testing every odd terminal $j\ge3$; in D take $c=0$ and test every odd terminal $j\ge7$ coprime to $15$. In B test all indicated odd terminals, including the case excluded for large $d$; in C use the specified fixed hole. In the variable-terminal cases make a separate degree-one transition at each eligible position, including the possibility of a terminal at the final position. Iterate the other transitions with degree two. The state-set key has period $210$ in the position and includes $\min(i,13)$ to distinguish the first twelve positions; the final test is made whenever $i=q-1$ with $q\ge14$ divisible by $14$. As in Lemma~\ref{lem:common-path-periodic}, exact repeated keys close all variable-terminal prefixes and all tails. The final tests use the extra seven-jump only at that final position, not in the ordinary continuation. This proves the indicated profiles by the finite closure in the table below.

\emph{Block orders with a large odd prime divisor.}
In this case $q\ge2d\ge22$. Work first with width five and differences $1,3,5$ only. The residue $c$ need only be known modulo $15$. We verify the following three auxiliary conditions. The term \emph{ordinary} refers to the path profiles in the statement, excluding the specified case of B and including E and F.
\begin{enumerate}
\item[(i)] Ordinary paths exist when the even block order $q\ge22$ is coprime to $15$ and $c+q-1\not\equiv0\pmod{15}$.
\item[(ii)] Use profiles A--E on their indicated lower domains but with upper offset $L-1$. Suppose $L\ge20$ is even, $c+L-1\equiv13\pmod{15}$, and an odd offset $e\ge9$ satisfies $L-e\ge11$. For a variable odd terminal $t\ne e$, there is such a path containing the edge $\{e,e+1\}$. For C the fixed terminal is one, and the same assertion holds.
\item[(iii)] For the variable-terminal profiles A, B, D, E, take the odd terminal to be $t=e\ge9$ and use upper offset $L-1$, where $L\ge18$ is even, $L-e\ge9$, $c+L-1\equiv11\pmod{15}$, and $\gcd(L-e+2,15)=1$. There is a path containing $\{e-2,e+1\}$.
\end{enumerate}
In these tests we allow every odd terminal in the stipulated ranges with the required residues: all odd terminals at least three for A, odd terminals at least seven prime to $15$ for D, and odd terminals at least eleven prime to $15$ for E. In B the condition on $c+t$ is unchanged. This includes the prime terminals required for the applications.

The verification of (i) is the same periodic degree-one terminal and ordinary-tail test as before, now with period $30$, threshold $22$, and the final residue filters in (i). The root at four in E is preceded by the ordinary offsets two and three; in F the offsets one and two are deleted and the terminals three and four are fixed. To test a required edge of difference $s$ in (ii) or (iii), impose the additional transition condition that the chosen neighbor set at its larger endpoint contains the earlier position at distance $s$. This is exact because edges are processed at their larger endpoints. In (ii) keep two flags recording whether the variable terminal and the required edge have been processed; for the fixed-terminal case the first flag is set initially. At an eligible odd position branch to the terminal transition, and at an even position $i\ge10$ branch to the required edge from $e=i-1$. A one-step flag for the preceding terminal excludes $t=e$. Once the edge is processed, retain the saturated counter $\min(i-e,11)$, initially two at the next position. Together with the two flags, preceding-terminal flag, $i\bmod30$, $\min(i,20)$, and the retained state set, these determine the full transitions and acceptance tests. Traverse the finite graph of these keys until every reachable key has been processed. Test precisely the eligible final keys with both flags set.

In (iii) at an eligible terminal $e\ge9$ immediately require the edge at position $e+1$ with difference three. The tail keys use $i\bmod30$, $\min(i,20)$, $\min(i-e,9)$, and the retained state set; the residue of $e$ is fixed in that iteration. The condition involving $L-e+2$ is thus periodic. Repeated prefix and tail keys prove closure. In (ii) and (iii) the prescribed edge is tested as part of the same Hamiltonian-path state, not merely as another available edge in the graph.

The table records the full exact verification. Profiles count the residue and path-type cases, keys count the sums of distinct reachable keys in the respective iterations, and each final test accepts.
\begin{center}\small
\begin{tabular}{lrrr}\toprule
Test & Profiles & Keys & Accepting final tests\\\midrule
Large divisor, ordinary (i)&26&10694&2210\\
Large divisor, marked edge (ii)&25&16740&160\\
Large divisor, marked edge (iii)&18&9041&82\\
Divisor seven, boundary jumps&24&241411&17075\\\bottomrule
\end{tabular}
\end{center}
The file \texttt{anc/rooted\_paths/verify\_common\_path\_endpoint.py} implements the stated transitions and tests equality of repeated keys, or exhaustion of the reachable key set in (ii). There is no upper bound on block order or on terminal or marked-edge position in these tests. The seven-divisor case specializes phases to the first twelve and final positions as described above. For the large-divisor tests the path alphabet and all state widths are independent of $d$.

It remains to pass from these bounded-jump paths to the desired offset sets. If the upper offset is nonexceptional modulo $15$, (i) applies. Profile F always falls under (i), since $c\equiv13$ and $c+q-1\equiv0\pmod{15}$ would imply $q\equiv3\pmod{15}$, contrary to the hypothesis. In all other profiles requiring repair, $c+q-1\equiv0\pmod{15}$, and the terminal is not $q-1$. For A and D this follows because $c\equiv0$ and $q-1$ would be composite; for B it follows from the unit condition; for C and E it is immediate.

Put $e=q-d-2$. Then $e$ is odd, $e\ge d-2\ge9$, and both $q-2$ and $q-1$ are omitted from the lower interval ending at $q-3$. If the terminal is not $e$, use (ii) with $L=q-2$. Replace the prescribed edge $\{e,e+1\}$, in its appropriate orientation, by the path
\[
 e,\ q-2,\ q-1,\ e+1 .
\]
The two nonconsecutive differences are $d$. Their endpoint residues modulo $d$ are respectively $-2,-1$, because $d\mid c,q$. Thus both jumps are coprime. Since the deleted upper pair was not included in the lower path, this gives the required original path.

If the terminal is $e$, use (iii) with $L=q-4$. Its hypotheses hold: $L-e=d-2\ge9$ and $\gcd(L-e+2,15)=\gcd(d,15)=1$. Replace the prescribed edge $\{e-2,e+1\}$ by
\[
 e-2,\ q-4,\ q-3,\ q-2,\ q-1,\ e+1 .
\]
The two jumps of difference $d$ have residues $-4,-1$ modulo $d$, hence are coprime. All four added labels are new, and neither prescribed endpoint changes. This proves the large-divisor assertion and the lemma.
\end{proof}

\begin{theorem}[Universal common pendant-path preservation]\label{thm:common-path-universal}
Let $q\ge2$ be any integer and let $G$ be a graph of order $n\ge1$ with $\tau^{(q)}(G)<\infty$. Adjoin a path of length $q-1$ at each vertex of $G$, identifying one endpoint of the new path with that vertex. Then the resulting graph $G_q$ is uniformly prime.

In particular, attaching pendant paths of any fixed positive common length to every vertex of a uniformly prime graph preserves uniform primality. There is no restriction on the length, order, maximum degree or connectivity of the core. For even $q\ge10$ not a power of two one may take
\[
 \tau(G_q)\le2qQ_{2q}\bigl(\pi(qn)+2\bigr)\tau^{(q)}(G).
\]
\end{theorem}
\begin{proof}
Odd $q$ and powers of two are covered by Theorem~\ref{thm:common-path-preservation}, and even orders divisible by three or five by Theorem~\ref{thm:common-path-three-five}. Any remaining even order $q$ has an odd prime divisor; choose $d=7$ if $7\mid q$, and otherwise choose any odd prime divisor $d\ge11$. Thus Lemma~\ref{lem:common-path-endpoint-repair} applies.

For the interval of order $N=qn$ orient its odd extreme first, with signed start $a$. The cases $Q_q\nmid a$ and $Q_N\mid a$ follow from Theorem~\ref{thm:even-path-affine-coverage}. Otherwise the least odd prime $p<N$ not dividing $a$ satisfies $p>q$. Form the same disjoint paired and singleton blocks as in the proof of Theorem~\ref{thm:common-odd-local-criterion}; the remote region starts at offset $c$, where $q\mid c$, $q\le c<p$, $Q_q\nmid c$, and $p=c+t$. In particular $d\mid c$. When working inside the initial block, use residue $0$, since $Q_q\mid a$. In a remote block translate offsets by $a+c$. Every difference allowed in the local lemma is less than $q$ and is coprime at the translated labels whenever it passes the stated residue tests, as every odd prime less than $q$ divides $a$.

In a remote pair use root offset two and the symbolic paired construction of Theorem~\ref{thm:common-odd-local-criterion}. Profile A supplies the initial path to a missing odd prime $j<q$ with $j\nmid c$. In a singleton with $t\ne1$ use profile B, unless it is the excluded large-divisor case. Borrow $c,c+1$, use the first-block path to $j$ then $c,c+1$, and append offsets $0,1$ to the short remote path ending at $p$. If $t=1$ and $c\not\equiv0\pmod{15}$, profile C instead supplies a path after borrowing $c,c+v$; $v\nmid c$ by construction. Again profile A and the two long joins in the local criterion apply. These cases retain root offset two in every block.

For a singleton with $t=1$ and $c\equiv0\pmod{15}$ use the change to root offset four from Theorem~\ref{thm:common-path-three-five}. Choose the missing prime $j<q$ with $j\nmid c$, so $j\ge7$. Borrow $c+2,c+3$. The initial path is $(4,5,\ldots,q-1,2,3,c+2,c+3)$; its long joins have relatively prime offsets and differences below $p$. The remote path is profile D translated by $c$, followed by $(c,c+1=p,0,1)$. Its appended prime jumps are coprime since $j\nmid c$ and $p\nmid a$. Both paths have order $q$ and together partition the initial and remote blocks.

The only remaining case is a singleton with $d\ge11$, $c\equiv13\pmod{15}$ and $t=3$. Again prescribe root offset four. This time borrow $c+2,c+1$, in that order. Use profile E at residue zero for the initial path from four to $d$ through $[2,q-1]$, and append $(c+2,c+1)$. The jump from offset $d$ to $c+2$ has positive difference $c+2-d<p$ and relatively prime offsets, because $d\mid c$ and $d$ is odd. By minimality of $p$ every possible common odd prime divides $a$ and therefore cannot divide both offsets. For the remote singleton translate profile F by $c$ and append $(0,1)$, as its terminal offset is precisely $p=c+3$. The jump of difference $p$ is coprime. The borrowed positions are exactly the deleted pair in F, so the two paths partition the initial and remote singleton blocks and both start at their intended roots.

In either offset-four case the other block paths are obtained from their ordinary and paired cycles opened at offset four, which is retained in both members of every pair. No block is used twice. Since the common progression at offset two or four modulo $q$ is reduced, affine transfer labels the core with all its edges coprime. The indicated paths cover the rest of the full interval, and signed reflection can be undone. This proves uniform primality for every start.

For the template bound fix the odd divisor $d$ when it is used. The two coverage cases or least missing prime $p$, starting residue modulo $qQ_{2q}$, orientation, and relaxed template of the core determine all block positions, the selected root offset, and the deterministic local path choices. Thus the template counting argument of Theorem~\ref{thm:common-odd-local-criterion} applies without a new multiplicative factor.
\end{proof}

\subsection{Constant common-path augmentation at bounded degree}\label{sec:bounded-degree-constant-corona}

The preceding preservation theorem assumes finite relaxed template complexity for the core. We now show that a fixed finite set of primes suffices for \emph{every} graph of bounded maximum degree, even if the graph itself is not uniformly prime. The main difficulty is that an interval may contain individual labels divisible by almost all relevant primes, so a maximum-degree bound for the entire conflict graph is unavailable. Geometric differences supply compatible neighborhoods for these exceptional labels. We then use a graph-packing switch (cf.~\cite{SauerSpencer1978}) to complete the bijection.

\begin{theorem}[Uniform relaxed primality at bounded maximum degree]\label{thm:bounded-degree-relaxed-universal}
For every integer $D\ge1$ there exists an integer $P_D\ge2$, depending only on $D$, with the following property. For every finite simple graph $G$ of maximum degree at most $D$ and order $n\ge1$, and every positive integer $a$, there is a bijection $f:V(G)\to[a,a+n-1]$ for which no edge has a common prime divisor greater than $P_D$. In fact, the residue classes forbidden at the primes $P_D<p<n$ may be prescribed arbitrarily and independently: there is a bijection to $[0,n-1]$ for which no edge has both offsets in the prescribed class modulo any such prime.

Equivalently, if $Q_D=\prod_{p\le P_D}p$, then $\tau^{(Q_D)}(G)<\infty$ for every graph of maximum degree at most $D$. Every progression of length $n$ with step divisible by $Q_D$ and initial term coprime to the step admits a coprime labeling of $G$.
\end{theorem}
\begin{proof}
We prove the arbitrary-residue assertion. Fix $D$ and set
\[
 \sigma=\frac1{16D},\qquad \eta=\frac1{1000D^2},\qquad M=1+D+D^2+D^3.
\]
Let $P\ge\max(2,2^D)$ be a constant to be chosen, and for every prime $P<p<n$ prescribe a class $s_p\bmod p$. On the offset set $I=[0,n-1]$ define the conflict graph $B$ by joining distinct offsets if both belong to $s_p$ for some such $p$. Set
\[
 w(i)=\sum_{\substack{P<p<n\\i\equiv s_p\ ({\rm mod}\ p)}}\frac1p,
 \qquad E=\{i\in I:w(i)>\sigma\}.
\]
Call the labels in $E$ exceptional and all other labels ordinary. For a prime counted in $w(i)$ there are at most $\lfloor i/p\rfloor+\lfloor(n-1-i)/p\rfloor\le n/p$ other offsets in its class. Thus $d_B(i)\le nw(i)$; in particular ordinary labels have conflict degree at most $\sigma n$. Also, since $p<n$, the number of offsets in any one class modulo $p$ is at most $n/p+1\le2n/p$. It follows that
\[
 \sum_{i\in I}w(i)\le 2n\sum_{p>P}p^{-2}\le 2n/P,
 \qquad |E|\le 2n/(P\sigma).
\]
Choose $P$ large enough that $|E|\le n/(4M(D+1))$ for every $n$.

\emph{Geometric neighborhoods.}
For $n\ge3$ set $L=1+\lfloor\log_2((n-1)/2)\rfloor$. Every $i\in I$ has at least one direction $\epsilon_i\in\{-1,1\}$ in which all the $L$ offsets $i+\epsilon_i2^j$ ($0\le j<L$) lie in $I$. We show that for any $i\in I$ and either sign, at most $\eta L$ of the in-range offsets $i\pm2^j$ are exceptional, provided $n$ is sufficiently large and $P$ is sufficiently large in terms of $D$ only.

Indeed, for an odd prime $p$ the condition $i\pm2^j\equiv s_p\pmod p$ is either impossible or confines $j$ to one class modulo $o_p=\operatorname{ord}_p(2)$. It holds for at most $L/o_p+1$ exponents in the given range. The same bound applies when restricting to in-range offsets. Summing weights over the sequence gives at most
\[
 L\sum_{p>P}\frac1{p o_p}+\sum_{p<n}\frac1p.
\]
Since $p\mid2^{o_p}-1$, we have $o_p\ge\log_2(p+1)$. The series $\sum_p1/(p\log(p+1))$ converges by partial summation from the prime reciprocal sum estimate $\sum_{p\le x}1/p=\log\log x+O(1)$. Hence increasing $P$ makes the coefficient of $L$ in the first term at most $\sigma\eta/2$. The second term is $O(\log\log(2n))=o(L)$, so choose a threshold $n_0=n_0(D)$ after which it is at most $\sigma\eta L/2$ and $L\ge16D$. Every exceptional offset contributes more than $\sigma$, proving the claim. Finally increase $P$ to at least $n_0$; if $n\le n_0$ there are no prescribed primes and any bijection works. All previously established bounds are retained upon increasing $P$.

\emph{Disjoint compatible neighborhoods for exceptional labels.}
Assume $n>n_0$. For each $i\in E$ use its selected direction, and partition the exponent range $[0,L-1]$ into $\lfloor L/D\rfloor$ disjoint consecutive groups of $D$ exponents (discard the remainder). Each group specifies a $D$-element set of offsets. Discard the groups containing any exceptional offset. The geometric estimate leaves at least
\[
 \lfloor L/D\rfloor-\eta L\ge L/(2D)
\]
choices for each $i$. Within a surviving group, each offset differs from $i$ by a power of two; two offsets in the same group differ in absolute value by $2^j(2^k-1)$ for some $j\ge0$ and $1\le k\le D-1$. All prime factors of these differences are at most $P$. Consequently the group together with its center $i$ is a clique in the complement of $B$.

A given ordinary offset $x$ can belong to candidate groups of at most $2\eta L$ exceptional centers: every such center has the form $x\pm2^j$ for $0\le j<L$, and the two signed sequences have at most $\eta L$ exceptional offsets each. For a fixed center its candidate groups are disjoint. Choose one surviving group for each exceptional center independently and uniformly. For every pair of intersecting groups at distinct centers, make a bad event that both specified groups are chosen. Each event has probability at most $(2D/L)^2$. For a fixed center, the number of these events involving it is at most
\[
 \lfloor L/D\rfloor\,D\,(2\eta L)\le2\eta L^2,
\]
by counting each possible shared offset, allowing overcount. An event depends only on the choices at its two centers, so its dependency degree is at most $4\eta L^2$. With our choices of constants and $L\ge16D$, we have
\[
 e(2D/L)^2(4\eta L^2+1)
 =e(16D^2\eta+4D^2/L^2)<1.
\]
The symmetric Lov\'asz local lemma~\cite{UPGAlonSpencer} therefore gives mutually disjoint surviving groups, one for every exceptional center. When there are no bad events the conclusion is immediate. All group elements are ordinary, so the groups also avoid every exceptional label.

\emph{Assign the exceptional labels and complete by switching.}
In $G$ choose $|E|$ vertices at pairwise graph distance at least four (vertices in different components have infinite distance). A greedy procedure works since a ball of radius three contains at most $M$ vertices, and $M|E|\le n/4$. Assign these vertices bijectively to $E$. Assign their neighbors injectively to the corresponding chosen groups of ordinary labels; each has at most $D$ neighbors, and all groups are disjoint. These closed vertex neighborhoods are disjoint and have no edges between them, by the distance-four condition. All edges within each neighborhood are compatible by the clique property. Fix the resulting partial assignment on the union $F$ of these closed neighborhoods. We have $|F|\le(D+1)|E|\le n/4$. Every exceptional label is assigned, all remaining labels are ordinary, and every neighbor of a vertex having an exceptional label belongs to $F$.

Extend the partial assignment arbitrarily to a bijection $g:V(G)\to I$ and among all such extensions choose one minimizing the number of conflicting edges. If a conflicting edge remains, it has an endpoint $u\notin F$. The label $g(u)$ and the labels of all neighbors of $u$ are ordinary. Seek a vertex $v\notin F$, distinct from and not adjacent to $u$, with which to swap labels. At most $D\sigma n$ vertices $v$ have a label conflicting with the label of any neighbor of $u$ (use the ordinary degree bound for each neighbor). At most $D\sigma n$ vertices $v$ have any neighbor whose label conflicts with $g(u)$: at most $\sigma n$ labels conflict with $g(u)$, corresponding to as many vertices, each with at most $D$ neighbors. Excluding also $F$ and $u$ and its neighbors removes at most
\[
 n/4+2D\sigma n+D+1=3n/8+D+1<n
\]
vertices, since $n>n_0$ and $L\ge16D$. Choose one of the remaining vertices. Swapping the labels at $u,v$ creates no conflict on any edge incident to them by construction, and does not affect any other edge or any fixed assignment. It eliminates at least the original conflicting edge, contradicting minimality. Thus the bijection has no conflict.

This proves the residue assertion with $P_D=P$. For the interval starting at $a$, put $s_p=-a\pmod p$. A common prime of distinct labels is necessarily smaller than $n$, so the same bijection proves the first assertion. There are only finitely many offset bijections, hence taking all that occur gives finite relaxed template complexity. The progression assertion follows from Lemma~\ref{lem:affine-rooted-transfer} and the monotonicity of relaxation under enlarging its prime set.
\end{proof}

\begin{corollary}[Constant common pendant lengths for arbitrary bounded-degree cores]\label{cor:bounded-degree-constant-corona}
For each $D\ge1$ there is a fixed integer $Q_D$ such that, for every finite simple graph $G$ of maximum degree at most $D$ and every positive multiple $q$ of $Q_D$, the graph obtained from $G$ by attaching one pendant path of length $q-1$ at each vertex is uniformly prime. In particular every such $n$-vertex graph has a uniformly prime induced host of order $Q_D n$ obtained solely by attaching equal pendant paths. Its maximum degree is at most $D+1$; it is connected if and only if $G$ is connected, and its only cycles are the cycles already in $G$.
\end{corollary}
\begin{proof}
Use $Q_D$ from Theorem~\ref{thm:bounded-degree-relaxed-universal}. Since $Q_D\mid q$, the relaxed complexity $\tau^{(q)}(G)$ is finite. Theorem~\ref{thm:common-path-universal} then applies. The structural assertions follow from the attachment operation itself. For an entirely symbolic alternative with rooted tree factors, Theorem~\ref{thm:even-rooted-corona-preservation} gives the same constant-order multiplication and cycle preservation by using the rooted corona of a path of order $q/2$, since $Q_D$ is even.
\end{proof}

This establishes a constant common attachment length without any bound on the order, bandwidth, treewidth or chromatic number of the core other than that implied by its degree. The common-path conclusion uses the earlier common-path theorem, whereas the relaxed primality theorem itself uses no finite computational certificates. The common length may be chosen from a fixed infinite progression; the result does not assert that every sufficiently large common odd length works for all cores of maximum degree $D$.

\begin{corollary}[Degree preservation with bounded additive diameter]\label{cor:bounded-diameter-degree-preserving}
Fix integers $D\ge3$ and $L\ge1$. Let $G$ be a connected graph of order $n$ and maximum degree at most $D$. Suppose every vertex of degree $D$ is the root of a pendant path of length at most $L$ whose internal vertices have degree two and whose other endpoint is a leaf. Then there is a connected uniformly prime induced extension $G^+$ of $G$ with
\[
 |V(G^+)|\le qn,\qquad \Delta(G^+)\le D,\qquad
 \operatorname{diam}(G^+)\le\operatorname{diam}(G)+2(q-1),
\]
where $q$ depends only on $D,L$. No new cycles are created. In particular, this applies to all bounded-degree trees in which every vertex of maximum permitted degree has a leaf neighbor.
\end{corollary}
\begin{proof}
For each degree-$D$ vertex choose one path as in the hypothesis. The chosen paths have distinct roots and are disjoint: their interiors and terminal vertices have degrees at most two, so no other root can belong to such a path, and following a pendant chain from its leaf towards the first degree-$D$ root precludes intersection with a chain at a different root. Delete all their vertices other than the roots. The remaining graph $H$ is nonempty and connected, its distances between surviving vertices are unchanged, and $\Delta(H)\le D-1$. Take $q$ to be any multiple of $Q_{D-1}$ from Corollary~\ref{cor:bounded-degree-constant-corona} with $q-1\ge L$. Attach a path of length $q-1$ at every vertex of $H$, obtaining $G^+$. It is uniformly prime by that corollary. At a root where a path was deleted, its original path is identified with the initial segment of the new path of its original length. At the other vertices no identifications are needed. Thus $G$ appears as an induced subgraph, and all further vertices belong to terminal paths. The new maximum degree is at most $D$, the order is $q|V(H)|\le qn$, and the only cycles are those already in $H$, hence those of $G$. Each new vertex is at distance at most $q-1$ from its root in $H$, proving the diameter estimate, including the singleton case.
\end{proof}

This differs from the general degree-preserving linear-order host of Theorem~\ref{thm:degree-preserving-general}: under the present local path hypothesis it also controls the diameter additively. Without that hypothesis the present common-path construction does not preserve the maximum degree.

\subsection{Unequal short attachments: sharp obstructions and star repairs}

The common-length theorem cannot be strengthened by dropping the equality of the lengths. For the general augmentation $G(\mathbf r)$ use the notation $S=\{v\in V(G):r_v\text{ is even}\}$ of Proposition~\ref{prop:path-corona-independence}.

\begin{corollary}[Bipartiteness characterizes eventual universal preservation]\label{cor:arbitrary-profile-bipartite}
For a fixed nonempty graph $G$, the following are equivalent:
\begin{enumerate}
\item $G$ is bipartite.
\item There exists $h$ such that $G(\mathbf r)$ is uniformly prime for every profile with $r_v\ge h$ at every vertex.
\end{enumerate}
If $G$ is not bipartite, there is already a failing profile with lengths in $\{1,2\}$, and there exist failing profiles with arbitrarily large minimum length.
\end{corollary}
\begin{proof}
If $G$ is bipartite, every induced $G[S]$ is bipartite and has independence number at least $\lceil |S|/2\rceil$. Theorem~\ref{thm:path-coronas-no-ratio} gives the assertion uniformly over all sufficiently large lengths, including arbitrary ratios. Conversely a shortest odd cycle in a nonbipartite finite simple graph is induced: a chord would divide it into two shorter cycles, one odd. For its vertex set $S$, say $|S|=2j+1$, we have $\alpha(G[S])=j$. Assign length two on $S$ and length one elsewhere. The necessary independence condition of Proposition~\ref{prop:path-corona-independence} fails. Increasing any of the lengths by an even amount preserves $S$ and this obstruction, proving the last assertion.
\end{proof}

Bipartiteness cannot replace the common-length hypothesis for universal preservation at all positive lengths, even for uniformly prime trees.

\begin{theorem}[Sharp first failure for heterogeneous tree attachments]\label{thm:mixed-tree-first-failure}
Among all augmented trees $G(\mathbf r)$ with $G$ a uniformly prime tree and every $r_v\ge1$, the least order of a non-uniformly-prime example is $21$. At that order the core and profile are unique up to isomorphism: $G=K_{1,9}$, with length two at its center and length one at each leaf. The necessary independence inequality holds for this profile.
\end{theorem}
\begin{proof}
A one-vertex core produces a path. For a tree core of order $m\ge2$, every original vertex has degree at least two in the augmentation, and exactly the $m$ new path tips are leaves. Such an augmented tree has at least two nonleaves, and hence is not a star. The established tree classifications (Theorems~\ref{thm:trees-through-seventeen} and~\ref{thm:first-nonstar}) exclude a failing augmentation of order at most twenty. At order twenty-one the unique nonstar obstruction is $T_{10}=\mathsf S_{0,10}$. Its ten leaves imply $m=10$. Its hub is an original vertex because an added path vertex has degree at most two; its degree before augmentation was nine. Hence the core is $K_{1,9}$, which is uniformly prime by the star classification. The only possible lengths are two at the hub and one at each of its original leaves. Conversely these lengths produce $T_{10}$, whose explicit witness is in Proposition~\ref{prop:T10-explicit}. Here $S$ consists solely of the hub, so $\alpha(G[S])=1=\lceil |S|/2\rceil$. Thus the independence obstruction does not detect this failure.
\end{proof}

For a more detailed comparison consider a star core with $d$ leaves. Put a unit path at each leaf and a path of length $t$ at the hub; denote the resulting spider by $J(d,t)=S(\underbrace{2,\ldots,2}_{d},t)$. Its order is $2d+t+1$. The shortest heterogeneous failure can be repaired by increasing the hub attachment by either one or two edges. The following arithmetic criterion also applies to stars of unrestricted degree.

\begin{proposition}[One four-edge leg: exact opposite-parity criterion]\label{prop:four-leg-opposite-near}
Let $d\ge1$, $N=2d+5$. Then $J(d,4)$ is uniformly prime if and only if every interval $[a,a+N-1]$ contains an even offset $i$ for which at most one odd offset $j$ satisfies $\gcd(a+i,a+j)>1$.
\end{proposition}
\begin{proof}
All legs are even. The unique independent set of size $(N+1)/2=d+3$ consists of the hub and all vertices at even distance from it: omitting the hub loses one vertex from the maximum size, and including it forces the unique alternating maximum set on each remaining odd path. For an even interval start, the even labels must occupy that set. The hub has $d+1$ neighbors among the $d+2$ odd labels, so at most one odd offset can be noncoprime to its even offset. Since the coprimality of opposite offsets depends only on odd primes below $N$, odd starts can be translated to even ones by the product of those primes. Necessity follows for every start.

For sufficiency put the prescribed label $a+i$ at the hub. Work on the two runs on either side of it, numbering positions outwards by $1,2,\ldots$. Both runs have even length. If no odd position is bad (noncoprime to the hub), choose a consecutive four-position segment in a run of length at least four, starting at an odd position. Such a run exists because $d\ge1$. If the unique bad odd position is $u$, then $u\ge3$ because position one is always coprime to the hub. Select the consecutive segment $u-2,u-1,u,u+1$ in its run; it exists since the run ends at an even position. In either case the selected segment begins with a good label and is the four-edge leg, traversed outwards. Deleting it leaves even runs starting at odd positions, which split into consecutive pairs. Their first positions are good, and each pair forms a two-edge leg. Every edge away from the hub has difference one, proving sufficiency. This construction uses exclusively opposite-offset edges.
\end{proof}

\begin{lemma}[A three-edge leg from a one-sided near relative prime]\label{lem:three-leg-one-sided}
Let $d\ge1$ and $N=2d+4$. Write $x_i$ for the label at offset $i$ in either numerical orientation of an interval of order $N$. If in at least one orientation there is an even offset $i\le N-4$ such that no $x_j$ at an odd offset $j<i$ is noncoprime to $x_i$ and at most one $x_j$ at an odd offset $j>i$ is noncoprime to it, then the interval labels $J(d,3)$.
\end{lemma}
\begin{proof}
The run to the left of offset $i$ has even order, and the right run has odd order at least three. In the latter run select the first triple if no odd position is bad, and otherwise the triple of positions $u-2,u-1,u$ for the unique bad odd position $u\ge3$. Its first position is good. The selected triple defines the three-edge leg. Partition each remaining even run into consecutive pairs, orienting each pair from its good odd position to the even position (in particular reversing the pairs in the suffix following the triple). The construction works in the opposite orientation by reading offsets backwards; all edge coprimalities are unchanged by the reindexing.
\end{proof}

\begin{theorem}[Exact short repairs for every uniformly prime star core]\label{thm:mixed-star-short-repair}
For $1\le d\le15$ and $t\in\{1,2,3,4\}$ the graph $J(d,t)$ is uniformly prime except when $t=2$ and $9\le d\le15$. In particular, every failing star augmentation of this form becomes uniformly prime by either a one-edge or a two-edge increase of the central attachment.
\end{theorem}
\begin{proof}
The case $t=1$ is the common one-leaf corona of $K_{1,d}$, and $t=2$ is the fully subdivided star $\mathsf S_{0,d+1}$. The star and subdivided-star classifications give the assertions for these cases. For the other two cases we verify the opposite-parity conditions of Proposition~\ref{prop:four-leg-opposite-near} and Lemma~\ref{lem:three-leg-one-sided} by a short residue-demand calculation.

Fix the order $N$. Only odd primes $p<N$ contribute to noncoprimality between opposite offsets. Call a prime small when $2p\le N-1$, large otherwise, and write $b$ for the number of large primes. A large prime can cause at most one opposite-parity noncoprime pair: its selected multiple class has at most two members. Enumerate one residue $r_p$ modulo each small prime $p$, representing the offsets whose labels are divisible by $p$. For each even offset $i$, let $A_i$ be the set of odd offsets $j$ for which some selected small prime has $i\equiv j\equiv r_p\pmod p$. These are exactly the bad partners already supplied by small primes.

For odd $N=2d+5$, blocking the criterion of Proposition~\ref{prop:four-leg-opposite-near} would require at least two bad partners at every even offset. Thus at least
\[
 D_4=\sum_{i\text{ even}}\max\{0,2-|A_i|\}
\]
large primes would be needed, since each supplies at most one opposite-parity pair. In the table below the minimum of $D_4$ over the small-prime residue choices exceeds $b$ at every required odd order.

For even $N=2d+4$, use only even offsets $i\le N-4$. To block the one-sided criterion in the stated orientation, each such offset must have a bad partner below it or at least two above it. If $A_i$ already has a member below $i$ or has size at least two, there is no further demand. Otherwise a lower bound on the number of additional large primes required at $i$ is one if $|A_i|=1$ or some large prime is at most $i$, and two in all other cases. Indeed, when $A_i$ is empty and no large prime is at most $i$, a new bad partner below $i$ is impossible, so two above are needed. Let $D_3$ be the sum of these lower bounds. A necessary condition for blocking the forward orientation is $D_3\le b$. In the reverse orientation the small-prime residues become $N-1-r_p$ modulo $p$. Therefore it suffices to check that no residue choice with $D_3\le b$ has its reflected choice also satisfying this inequality.

The finite calculation is recorded below. The columns $c_3,c_4$ give the number of small-prime residue choices, $b_3,b_4$ the available large-prime counts, $e_3$ the number of forward choices with $D_3\le b_3$, and $m_4$ the minimum of $D_4$. For each of the $e_3$ choices the reflected choice has $D_3>b_3$.
\begin{center}\small
\begin{tabular}{rrrrrrr}\toprule
$d$ & $c_3$ & $b_3$ & $e_3$ & $c_4$ & $b_4$ & $m_4$\\\midrule
1&1&2&0&3&1&6\\
2&3&2&0&3&2&8\\
3&3&2&0&15&1&7\\
4&15&2&0&15&2&7\\
5&15&3&0&105&2&7\\
6&105&2&0&105&2&7\\
7&105&3&0&105&3&8\\
8&105&4&0&105&4&8\\
9&105&4&0&1155&3&7\\
10&1155&4&7&1155&4&7\\
11&1155&4&1&15015&3&7\\
12&15015&3&0&15015&3&8\\
13&15015&4&2&15015&4&8\\
14&15015&5&6&15015&5&8\\
15&15015&5&6&255255&4&7\\
\bottomrule\end{tabular}
\end{center}
The exact loops are implemented in \texttt{anc/rooted\_paths/verify\_mixed\_star\_repair.py}; an independent direct-pair implementation is \texttt{anc/rooted\_paths/verify\_mixed\_star\_repair.cpp}. The 380908 enumerated small-prime residue choices exhaust the respective reduced periods. No assumptions about primality of the actual interval labels are made. By the two constructions, the tests imply uniform primality of $J(d,3)$ and $J(d,4)$, completing the classification.
\end{proof}

\paragraph{Remaining short-profile problem.}
The independence criterion of Proposition~\ref{prop:path-corona-independence} is necessary for all lengths, but Theorem~\ref{thm:mixed-tree-first-failure} shows that it is not sufficient even for a uniformly prime bipartite core. The subclass in which every pendant length is odd has no independence obstruction. The common-length case is settled by Theorem~\ref{thm:common-path-universal}.

\subsection{One exceptional attachment and arbitrary marked roots}

For a prime power $q$, say that a vertex $v$ of $G$ has \emph{two-sided relaxed boundary access at step $q$} if, on every positive progression of length $|V(G)|$ and difference $q$ with first term coprime to $q$, there are coprime labelings of $G$ placing $v$ at either prescribed extreme, separately. This condition holds at every vertex of a vertex-transitive graph of finite $\tau^{(q)}$, by Lemma~\ref{lem:affine-rooted-transfer} and transport by automorphisms.

\begin{theorem}[One exceptional rooted factor]\label{thm:one-exception-factor}
Let $q=p^h$, where $p$ is prime and $h\ge1$, and let $q'\ge2$ satisfy $q'\not\equiv1\pmod p$. At a specified vertex $v$ of an $n$-vertex core $G$ attach a rooted graph of order $q'$, and at each other vertex attach a rooted graph of order $q$. Suppose $v$ has two-sided relaxed boundary access at step $q$, and each rooted factor admits a coprime labeling with its root at either prescribed extreme of any interval of its own order. Then the resulting graph is uniformly prime.
\end{theorem}
\begin{proof}
The order is $N=(n-1)q+q'$. The two extremes of any interval of order $N$ cannot both be divisible by $p$, since $p\nmid N-1$. Orient from an extreme coprime to $p$, using a signed interval if necessary, and call its starting label $a$. The core occupies the progression
\[
 a,a+q,\ldots,a+(n-1)q.
\]
By the access hypothesis there is a coprime labeling putting $v$ at its last term (signed reflection uses the other prescribed extreme when appropriate). Partition the full interval into $n-1$ successive blocks of order $q$, followed by one block of order $q'$. The assigned core labels are exactly their initial labels. The local boundary-access hypotheses label each rooted factor on its block. All edges are thus coprime and the interval is exhausted bijectively.
\end{proof}

\begin{corollary}[Odd-length exceptions on symmetric cores]\label{cor:odd-exception-transitive}
Let $G$ be a vertex-transitive graph with $\tau^{(2)}(G)<\infty$, and fix a vertex $v$. Adjoin a path of arbitrary positive odd length $t$ at $v$ and paths of common length $2^h-1$, $h\ge1$, at all other vertices. The result is uniformly prime. The same holds for any spanning subgraph of such a core, with the same specified vertex and length profile.
\end{corollary}
\begin{proof}
Use Theorem~\ref{thm:one-exception-factor} with $q=2^h$ and $q'=t+1$, both even. A path rooted at an endpoint has the required local boundary property by consecutive traversal. Vertex transitivity gives the global access property; $\tau^{(q)}=\tau^{(2)}$. Deletion of edges preserves all valid labelings. In particular cycles and hypercubes satisfy the relaxed hypothesis: a cycle can be ordered on the indices by traversing even indices increasingly and odd indices decreasingly, with successive cyclic differences one or two, and a hypercube by the binary ordering in which edge differences are powers of two. Thus the corollary includes their spanning subgraphs, without requiring transitivity of the subgraph.
\end{proof}

We next remove symmetry assumptions for a range of marked positions. In this subsection all ordinary attachments have length one. The exceptional path is at a single specified vertex $v$ and has positive odd length.

\begin{lemma}[A bridge between two odd labels]\label{lem:odd-exception-bridge}
Suppose a core has a coprime labeling on the odd progression $x_j=a+2j$ for $0\le j<n$ in an odd-start signed interval of order $2n+2$, and its marked vertex has label $x_i$. Put $y=a+2n$ and $d=n-i$. If some even label $e$ strictly between $x_i$ and $y$ is coprime to both, the graph with unit attachments except for a three-edge path at the marked vertex admits a coprime labeling on the full interval, with the marked path tip at $a+2n+1$. Such an even label always exists when $2d-1=1$ or a power of an odd prime.
\end{lemma}
\begin{proof}
Write $e_j=a+2j+1$, so $e=e_k$ for $i\le k<n$. Use the path
\[
 x_i,\ e_k,\ y,\ a+2n+1.
\]
For $i<j\le k$ give $x_j$ its preceding even neighbor $e_{j-1}$ as its leaf; for every other unmarked $j$ give it $e_j$. All these leaf edges are unit differences, and the even labels are exhausted without repetition. The two nontrivial edges of the marked path are coprime by hypothesis.

For $d=1$ use the common intervening neighbor. Otherwise, suppose $2d-1=p^h$. If $x_i+1$ is not coprime to $y$, then $p\mid x_i+1$, so $p\nmid x_i$. Since $y-1-x_i=p^h$, the even label $y-1$ is coprime to $x_i$ and to $y$. Thus at least one of the two boundary even candidates works.
\end{proof}

\begin{corollary}[Large orbits and prime-power distance access]\label{cor:odd-exception-orbit}
Let $\tau^{(2)}(G)<\infty$ and $n=|V(G)|$. Suppose that for every odd progression of length $n$ the marked vertex can receive an index $i$ with $2(n-i)-1$ equal to one or an odd prime power. Then any positive odd exceptional length at this vertex, with all other lengths one, preserves uniform primality of the augmentation. In particular the hypothesis holds if the automorphism orbit of the marked vertex has more than $n-g(n)$ members, where
\[
 g(n)=1+|\{p^h: p\text{ odd prime},\ h\ge1,\ p^h\le 2n-1\}|.
\]
\end{corollary}
\begin{proof}
For length one use the common corona. For a longer odd length $t$, orient the interval from its odd extreme, use affine transfer and Lemma~\ref{lem:odd-exception-bridge} on its first $2n+2$ labels, and append the remaining $t-3$ consecutive labels at the prescribed path tip. This gives the fixed length profile. For the orbit assertion there are $g(n)$ acceptable slots. Under any coprime labeling, the orbit of the marked vertex meets these slots by cardinality. Transporting by an automorphism assigns an acceptable slot to the marked vertex. Signed reversal does not affect this argument.
\end{proof}

The condition cannot be replaced by an assertion that the intermediate even bridge always exists. At distance $d=8$ take $x=17199$, $y=17215$. For odd differences $k=1,3,5,7,9,11,13,15$ the respective pairs $(\gcd(x,x+k),\gcd(y,x+k))$ are
\[
 (1,5),(3,1),(1,11),(7,1),(9,1),(1,5),(13,1),(3,1).
\]
Thus every possible even bridge fails. This is the first possible distance failure, since $2d-1$ is one or a prime power for $1\le d\le7$. It is an obstruction to the fixed-progression construction, not an obstruction to uniform primality of the augmented graph.

\begin{theorem}[One arbitrary odd exception on cores through order sixteen]\label{thm:odd-exception-sixteen}
Let $G$ have order $1\le n\le16$ and $\tau^{(2)}(G)<\infty$. At any prescribed vertex attach a path of any positive odd length, and at all other vertices attach unit paths. Then the resulting graph is uniformly prime.
\end{theorem}
\begin{proof}
The common unit case is already settled. For other lengths it suffices to label the three-edge exceptional path with its tip at the final label of an odd-start signed interval of order $2n+2$, and then append consecutive labels as in Corollary~\ref{cor:odd-exception-orbit}. Choose a core labeling on the first $n$ odd labels by affine transfer, and identify the core with a spanning subgraph of their entire coprimality graph. Let $i$ be the marked index and $d=n-i$. Among $1\le d\le16$ only $d=8,11$ have $2d-1$ neither one nor a prime power. For all other distances the bridge lemma applies.

At distances eight and eleven, retain only coprime edges whose differences have prime support in $\{2,3,5,7,11,13\}$. Every core edge is retained on the initial progression, because its index difference is at most fifteen. The retained-edge status is exactly periodic in the start modulo $2P$, where $P=15015$. The possible bad odd root residues modulo $2P$, computed by checking the intermediate even labels as in Lemma~\ref{lem:odd-exception-bridge}, are
\[
 \begin{array}{c|rr}
 d&\multicolumn{2}{c}{x_i\bmod 2P}\\\hline
 8&12815&17199\\
 11&7293&22715
 \end{array}
\]
All other residues admit a retained bridge. In the bad cases we may rearrange the core labels: rather than assuming a particular graph has a helpful extra labeling, we require an embedding of the \emph{entire initial coprime host} into $n$ of the $n+1$ odd labels.

The certificate \texttt{anc/rooted\_paths/rooted\_exception\_certificates.json} gives for each exceptional $(n,a,i)$, $a=x_i-2i\pmod{2P}$, an ordered list of new core offsets and one ordered path list for each old core index. For every row the independent verifier \texttt{anc/rooted\_paths/check\_rooted\_exception.py} checks the required residue coverage; a permutation of all $2n+2$ labels by the core and path lists; all original coprime-host edges and all new path edges with the retained prime support; path lengths three at index $i$ and one elsewhere; and the tip offset $2n+1$. There are two rows at each order $8,9,10$ and four rows at each order $11,\ldots,16$, for a total of thirty rows. The search for a row uses an embedding of the initial odd host into the chosen odd labels and an even-label matching, but the proof depends only on the verified lists. Every actual core is a spanning subgraph of that host, so the same row labels it, independently of its edge set. Periodicity and signed reflection cover all starts. The consecutive extension from the prescribed tip finishes the proof.
\end{proof}

The alternating assignment of a separate pair to every vertex does not by itself certify arbitrary profiles in $\{1,3\}$: a path of length three needs a suitable second odd label and two even labels simultaneously, and even for one fixed core progression the bridge condition may fail as above.

\begin{lemma}[A flexible mixed-order exchange]\label{lem:mixed-block-flexible-exchange}
Let $k\ge8$ be even, $u,v\ge6k+24$, $v$ even, and $Q_k>u+v$. Suppose that $z$ is odd and $Q_k\mid z$. Partition the interval into $A=[z-u,z-1]$ and $B=[z,z+v-1]$. Exchange the pair $z-3,z-2$ for the pair $z,z+1$. The two resulting sets admit coprime Hamiltonian paths rooted independently at any labels in the original middle thirds having the following parities: the root of $B$ is odd, and the root of $A$ is odd if $u$ is even and even if $u$ is odd. Here and below the middle third of $[a,a+L-1]$ means the interval with the first and last $\lceil L/3\rceil$ labels removed.
\end{lemma}
\begin{proof}
Throughout the joint interval $z$ is the only multiple of $Q_k$. Consequently every even subinterval of order at least $k$ avoiding $z$ at its endpoints has a special Hamiltonian cycle by Theorem~\ref{thm:special-even-cycle}. In particular this applies to $[z+2,z+v-1]$. Replace its first boundary edge by
\[
 z+2,\ z-3,\ z-2,\ z+3.
\]
The two jumps of length five are coprime since $5\mid z$. The new cycle accepts every prescribed root of $B$ by opening it at that root.

If $u$ is even, the same argument as in Lemma~\ref{lem:even-block-cycle-repair} applies: the interval $[z-u,z-5]$ has a special Hamiltonian cycle, and its upper boundary edge is replaced by the path
\[
 z-5,\ z-4,\ z-1,\ z,\ z+1,\ z-6.
\]
The jumps of length three and seven are coprime since $3,7\mid z$. Hence the modified $A$ also accepts its prescribed root.

Suppose $u$ is odd and put $d=z-u$, $c=z-5$. Both endpoints of $[d,c]$ are even. For any prescribed even root $y$ in the original middle third, the margins from $d$ and $c$ are at least $2k+4$. In particular $y+1$ lies strictly below $z$ and above $d$. Choose an odd prime $p<k$ not dividing $y+1$, which exists because $0<z-(y+1)<Q_k$. Put $w=y-p+2$. Then $[d,w]$ is an even interval of order at least $k$, with neither endpoint equal to $z$. Open its special cycle at $\{w-1,w\}$ to obtain a path from $w$ to $w-1$. The order
\[
 y,y-1,\ldots,w+1,\quad w,\ldots,w-1,
 \quad y+1,y+2,\ldots,c
\]
is a coprime Hamiltonian path of $[d,c]$: the only new jump has difference $p$ and is coprime by the choice of $p$. Its final edge is $z-6,z-5$, because the last increasing run has at least two labels. Replace this edge by
\[
 z-6,\ z+1,\ z,\ z-1,\ z-4,\ z-5.
\]
These are precisely the reverse of the earlier insertion, so every edge is coprime. The root $y$ remains unchanged and the path uses exactly the modified set $A$. All middle-third labels are retained by the exchanges, and the two resulting sets are disjoint and exhaust the original joint interval. This also proves the reflected version, in which the exceptional odd endpoint is the upper endpoint of an even block.
\end{proof}

\begin{lemma}[Simultaneous central domains for mixed orders]\label{lem:mixed-central-domains}
Partition an interval of positive integers into consecutive blocks of orders $L_i$, where $h=\min_iL_i$, $M=\max_iL_i$, $k\ge8$ is even, $h\ge6k+24$ and $Q_k>4M$. In an odd-order block prescribe the root's parity to be that of the block's initial label; in every even-order block prescribe an odd root. Suppose no odd endpoint of the whole interval divisible by $Q_k$ belongs to an even-order block. Then every choice of roots in the prescribed parities in their respective middle thirds extends simultaneously to disjoint coprime paths of the prescribed orders, partitioning the entire interval.
\end{lemma}
\begin{proof}
Call a label exceptional if divisible by $Q_k$. Distinct exceptional labels differ by at least $Q_k>4M$, so each block contains at most one. For every even-order block with an exceptional odd endpoint, use Lemma~\ref{lem:mixed-block-flexible-exchange} with the neighboring block across that endpoint (reflect when the endpoint is the upper one). The neighbor exists by hypothesis. If its order is odd, its endpoints are even, as the endpoint adjacent to the exceptional odd label has even parity. Thus the lemma realizes exactly the required parities of both roots, also after reflection. The repair pairs cannot overlap: if two pairs shared a block their exceptional labels would be at distance less than $4M$. The lemma applies since their total orders are at most $2M<Q_k$, and it leaves their entire middle thirds available.

In every remaining odd block with odd endpoints, open its Hamiltonian cycle at the prescribed odd root. For every remaining odd block with even endpoints use Theorem~\ref{thm:central-even-path}, which allows every prescribed central even root because $Q_k>L_i-1$ and the margins are at least $2k$. In a remaining even block, if neither endpoint is exceptional, use its Hamiltonian cycle; otherwise the exceptional endpoint must be even, and the last assertion of Theorem~\ref{thm:central-even-path} allows the prescribed odd root. These choices are independent across the repaired pairs and unrepaired blocks, so the paths use every label exactly once.
\end{proof}

\begin{theorem}[Polynomial mixed-parity criterion]\label{thm:mixed-path-corona-poly}
Let $G$ be a graph on $n\ge1$ vertices with maximum degree $\Delta$, put $D=\Delta+1$, and attach paths of positive lengths $L_i-1$ at its vertices. Write $h=\min_iL_i$, $N=\sum_iL_i$ and let $S$ be the set of vertices with odd $L_i$. Fix $R\ge1$ and $0<\varepsilon<1$, and suppose $\max_iL_i\le Rh$. Define
\[
 B(D,t)=D^{2+\varepsilon}+D\log(t+2)\log\bigl(2+D\log(t+2)\bigr).
\]
There is a constant $C_{R,\varepsilon}$ such that, whenever $h\ge C_{R,\varepsilon}B(D,n)$, the augmented graph is uniformly prime if and only if
\[
 \alpha(G[S])\ge\lceil |S|/2\rceil .
\]
Furthermore the sufficient threshold can be replaced by $C_{R,\varepsilon}B(D,b)$ if, for each of the two initial label parities, there is an ordering of the core of edge span at most $b$ having both of the following properties:
\begin{enumerate}
\item The vertices whose odd blocks start even form an independent set of $G$.
\item Each odd extreme of the full interval belongs to an odd-order block.
\end{enumerate}
The ordering and these two properties depend only on the length profile and the initial parity, not on the actual starting label.
\end{theorem}
\begin{proof}
The necessary condition is Proposition~\ref{prop:path-corona-independence}. The all-even block case $S=\varnothing$ of the first assertion is Theorem~\ref{thm:even-path-corona-bandwidth} with $b\le n-1$. Assume $S\ne\varnothing$. Take any positive interval of order $N$. Set $k=2\lfloor h/200\rfloor$, so for large $h$ we have $k\ge8$, $h\ge6k+24$, and $Q_k>4Rh$, the last by the prime number theorem (or the earlier primorial bound~\eqref{eq:tadpole-primorial} for large $h$ relative to $R$). Under the first threshold we also have $Q_k>N-1$: indeed $\log Q_k\ge c h$ for large $h$ with an absolute $c>0$, and $\log N\le\log n+\log(Rh)$, which is smaller than $ch$ on increasing the constant since $h\gg_{R,\varepsilon}\log(n+2)$. Thus the full interval contains at most one exceptional label.

Let $a$ be the first label and $q=|S|$. The starts of the $q$ odd blocks alternate in parity regardless of the placement of the even blocks. Exactly $\lceil q/2\rceil$ start even if $a$ is even and exactly $\lfloor q/2\rfloor$ if $a$ is odd. By the independence hypothesis choose an independent subset of $S$ of precisely that cardinality, then interleave its blocks with the remaining odd blocks in the required alternating sequence. Place the even blocks as a group after the odd sequence, unless the right extreme is an exceptional odd label, in which case put the even blocks before the odd sequence. The start parities of the odd blocks do not change. With this ordering, an exceptional odd extreme, if any, is in an odd block; the other extreme cannot be exceptional. All even roots will therefore be in the selected independent set. The edge span is at most $n-1$.

Under the additional ordering hypotheses of the second assertion, use the given ordering for the start parity instead. The global bound $Q_k>N-1$ is then unnecessary: the local inequality $Q_k>4Rh$ suffices, because condition 2 places every potentially obstructed odd extreme in an odd block. In either setting Lemma~\ref{lem:mixed-central-domains} furnishes independent central root domains with the property that vertices assigned even roots form an independent set of the core.

Choose the representatives from these domains by the sieve and local-lemma argument of Theorem~\ref{thm:even-path-corona-bandwidth}. Here is why the argument applies without modification of its numerical bound. Every domain has order $\gg_R h$ and one prescribed parity; choose candidates avoiding all odd primes at most $h^{1/2-\sigma}$, with $\sigma>0$ small enough that $(2+\varepsilon)(1/2-\sigma)>1$. Lemma~\ref{lem:interval-linear-sieve} (or the half-label interval for even roots) supplies $\gg_{R,\sigma}h/\log h$ candidates in each. A core edge cannot have both endpoints even, so only odd primes can cause a conflict. For endpoints whose block indices differ by at most $t$ (use $t=n$ in the first assertion or $t=b$ in the second), the two-range prime count in Theorem~\ref{thm:even-path-corona-bandwidth} therefore gives edge-conflict probability
\[
 O_{R,\sigma}\left(\frac{(\log h)^2}{h^{1/2-\sigma}}+
 \frac{\log h\,\log((t+1)h)}{h}\right).
\]
Independently chosen representatives have dependency degree at most $2\Delta-2$ on core edges; the bound $h\ge C_{R,\varepsilon}B(D,t)$ makes the displayed probability at most $1/(2eD)$ by the same numerical estimate. The local lemma provides a conflict-free selection (an edgeless core needs no local lemma). Now use the disjoint rooted paths of Lemma~\ref{lem:mixed-central-domains}. This labels all vertices and edges coprimely on the arbitrary interval, proving both sufficiency assertions.
\end{proof}

\begin{corollary}[Threshold consequences for arbitrary parity profiles]\label{cor:mixed-path-corona-consequences}
For fixed $R$ and any $\varepsilon>0$, comparable pendant lengths of arbitrary parities satisfy the exact independence criterion of Proposition~\ref{prop:path-corona-independence} once their minimum block order is at least $C_{R,\varepsilon}n^{2+\varepsilon}$. For bounded maximum degree the sufficient order is $O_{R,\Delta}(\log(n+2)\log\log(n+3))$. With the two ordering properties of Theorem~\ref{thm:mixed-path-corona-poly}, bounded maximum degree and bounded edge span give a constant sufficient order independent of $n$. In particular, for common positive even pendant lengths this constant conclusion holds whenever the core has a bounded-span ordering alternating between its two independent classes.
\end{corollary}
\begin{proof}
The first three assertions follow by substituting $D\le n$ or bounded $D$ into Theorem~\ref{thm:mixed-path-corona-poly}, reducing $\varepsilon$ to a number below one if necessary. For the final assertion all blocks are odd; their starts alternate in parity, so the even-start blocks lie in a single independent class and both extremes are in odd blocks. The ordering properties hold for both start parities.
\end{proof}

\section{Two prescribed terminals near the arithmetic threshold}
\label{sec:terminal480}

For $b=0,2$ let $h_{2,b}(G;u,v)$ have the requirements of
$h_2^*(G;u,v)$ except that exactly $b$ prescribed vertices outside
$\{u,v\}$ receive no attachment. We suppress the choice of these
vertices in the notation. All bounds below are uniform in this
choice, and $h_{2,0}=h_2^*$. Write $H_{\rm odd}(n)$ for the least
length guaranteeing $n$ pairwise coprime odd labels in every positive
interval. Since at most one member of a coprime set is even,
\[
 H_c(n)\le H_{\rm odd}(n)\le H_c(n+1).
\]

\begin{theorem}[Two-terminal transfer]\label{thm:terminal480}
Set $M_0=H_{\rm odd}(n)$ and $M_2=H_c(n)$. For each $b\in\{0,2\}$,
every connected $n$-vertex core with the prescribed vertices above
admits such a two-terminal uniformly prime extension at every order
\[
 N\ge M_b+C\sqrt{M_b}\log^2(2M_b)
\]
for all sufficiently large $n$, with an absolute $C$. In particular,
uniformly over the choices for the complete core,
\[
 \lim_{n\to\infty}\frac{h_{2,2}(K_n;u,v)}{H_c(n)}=1,\qquad
 \frac{h_2^*(K_n;u,v)}{H_c(n)}\longrightarrow1
 \quad\text{in natural density}.
\]
\end{theorem}
\begin{proof}
It suffices to work with $K_n$. After labeling we can delete all
unwanted core edges, retaining connectivity and the prescribed
trees. The auxiliary maximum degree will be at most four.

Put $M=M_b$, $T=\lceil K\sqrt M\log^2(2M)\rceil$ for a sufficiently
large fixed absolute $K$, and let $D$ be the least power of two
at least $T$. We use Lemma~\ref{lem:choice476} also for $M_0$.
Indeed its proof only uses $n\gg\sqrt M/\log(2M)$, which follows
from $c(M-1)\le n$ since otherwise every interval of length $M-1$
would supply $n$ odd members. The length restriction $4M$ in that lemma applies only
to the initial construction of order $N_*$ below. Any additional
terminal path will be labeled separately.

\paragraph{A flexible connection.}
In an oriented interval of $4D$ labels, pair consecutively and
index the odds $0,\ldots,2D-1$ in that direction. Use these odds
on a path of $2D$ vertices with their even partners as leaves.
Start at index zero, finish at $2D-1$, and put any index
$1\le i\le T-2$ at the $D$th vertex (positions start at one).
Let $\pi_t$ be the permutation of $0,\ldots,D-1$ from
Lemma~\ref{lem:flexible-endpoint} starting at zero and ending at $t$.
Use the following two lists in succession, with subtraction entrywise
and $\operatorname{rev}$ denoting reversal of a list:
\[
 \pi_i,\qquad \operatorname{rev}\bigl(2D-1-\pi_{D-1-i}\bigr).
\]
Both permutations exist since $1\le i\le T-2\le D-2$.
The second list starts at $D+i$ and ends at $2D-1$. The joining
labels differ by $2D$, and all other steps have difference two or
four between odds. The $T-2$ possible labels at position $D$ form
a progression of consecutive odds. Given at least $n/2$ available
partner labels outside this block in the initial interval,
Lemma~\ref{lem:choice476} lets us choose the position-$D$ label
and a coprime partner jointly.

\paragraph{Fixed graph.}
Give the $n-b$ nonbare clique vertices one neighbor each, called
their partner. Reserve two new terminal leaves. From each terminal
run a separate path of $2D$ vertices, each with a leaf of its own,
as just described. Join the $D$th vertex on each path to the
partner of $u$ on the left and of $v$ on the right, respectively.
Continue the left path with a plain path of
$M+120-2n+b$ additional vertices. Continue the right path with
$T$ additional vertices, each carrying a leaf, and put $b$ further
leaves at its last vertex. The plain path length in vertices is
positive since $M\ge2n-2$. The two attachments are disjoint trees,
the other partners are leaves, and the order is
\[
\begin{aligned}
 N_*&=n+(n-b)+2+8D+(M+120-2n+b)+(2T+b)\\
    &=M+122+8D+2T+b.
\end{aligned}
\]
Since $T\le D<2T$ and $b\le2$, we have
$N_*<M+124+18T\le4M$ for sufficiently large $n$.
In particular $C=18K+142$ suffices after allowing for the ceiling in $T$.
The two connection vertices have degree four, and the last right
vertex has degree $2+b$. All other auxiliary degrees are at most
three.

\paragraph{Allocation of the middle labels.}
Reserve the two extremes for the terminals and the next $4D$
labels from each extreme for the corresponding flexible connection.
Orient both from the outside inward. Between them allocate, from
left to right, an interval of length $M+120$ and a right reserve
of length $2T+b$. Select the clique labels from the central $M$
positions of the first interval, all odd when $b=0$.
Apply Lemma~\ref{lem:even476}, using its ordinary odd construction
when $b=0$. Write $b'$ for the number initially bare, so
$0\le b'\le b$. Return the first $f=b-b'$ right-reserve labels
to the middle. By the endpoint stability in that lemma the
residual path runs in increasing endpoint order and has
\[
 M+120+f-(2n-b')=M+120-2n+b
\]
vertices. Its first label adjoins the last odd of the left
connection by a unit step or a step of two between odds.
The same alternatives hold at both terminals.

\paragraph{Right continuation in either orientation of parity.}
Read the remaining $2T+b'$ labels from right to left, starting
next to the right connection. The first backbone label will be the
first odd in this order, again giving a valid junction. In what
follows, preceding and following refer to this traversal order.
We need one ordinary leaf at each of $T$ backbone vertices,
$b'$ additional local leaves at the end, and $f$ transferred leaves.
Index the odds from zero.
\begin{itemize}
\item If $b'=0$, use consecutive pairs and traverse the odds from
zero to any index $1,\ldots,T-1$ by Lemma~\ref{lem:flexible-endpoint}.
\item If $b'=1$ and both extremes are even, traverse the $T$ odds
from zero to any $i$ with $1\le i\le T-1$. Pair the odds before
$i$ with preceding evens and those after $i$ with following evens.
Give both adjacent evens to $i$.
\item If $b'=1$ and both extremes are odd, end at any $i$ with
$2\le i\le T-3$. Omit index $i+1$ as an additional leaf at $i$.
Pair odds before the omission with following evens and those after
it with preceding evens. Traverse $0,\ldots,i-2$, then $[i+2,T]$
from $i+2$ to $i+3$ by Lemma~\ref{lem:flexible-endpoint}, then
$i-1,i$. The two long jumps have label difference eight.
\item If $b'=2$ and the first label is even, use the first $2T$
labels in consecutive pairs with their odds in order. The last two
labels attach to the final odd by differences one and two.
If the first label is odd, use the first $2T-2$ labels in consecutive
pairs with their odds in order. The last four have parities odd,
even, odd, even. Use the third as final backbone label and the
other three as its leaves. The backbone jump has difference four.
\end{itemize}
Whenever $f>0$ the possible final labels form at least $T-4$
consecutive odds. Apply Lemma~\ref{lem:choice476} to these options
and the consecutive partners of odd clique labels, of which at
least $n-43$ are available. Transfer $f$ compatible partners to
the last right vertex, leaving exactly $b$ bare roots.
Now choose the left connection using the remaining $n-b$ partners,
then the right connection excluding the partner already chosen.
Thus the respective lower bounds on the three partner counts are
\[
 \underbrace{n-43}_{\text{transfer if }f>0},\qquad
 \underbrace{n-b}_{\text{left connection}},\qquad
 \underbrace{n-b-1}_{\text{right connection}}.
\]
Each is at least $n/2$ for large $n$, and half of the first count
is enough for the at most two transfers. Assign the corresponding roots
to $u,v$ and the bare labels to the prescribed bare vertices.
Clique symmetry makes these assignments simultaneous. The graph
is fixed and the terminal order has never been reversed.

Extending the right terminal by a path and using consecutive new
labels proves the result at every larger order. For the lower
bound, restriction to the interval between the terminals gives
$H_c(n)+2$ for either complete-core problem as in
Proposition~\ref{prop:terminal-arithmetic-lower}. This proves the
pointwise assertion. For the other assertion use
$M_0\le H_c(n+1)$ and the telescoping argument of
Corollary~\ref{cor:near-clique-density}: for each fixed
$\varepsilon>0$ only $O_\varepsilon(\log(2x))$ indices $n\le x$
have $H_c(n+1)>(1+\varepsilon)H_c(n)$, since $H_c$ is nondecreasing
and polynomially bounded.
\end{proof}

\begin{corollary}[Chains with identified or separated terminals]
\label{cor:terminal480}
For a sequence of cores as in Theorem~\ref{thm:terminal480}, choose
any of the guaranteed orders $N_i$ and either attachment condition
independently. For each successive pair one may identify the facing
terminals ($\ell_i=0$) or join them by a path of length $\ell_i\ge1$.
The chain is two-terminal uniformly prime of order
\[
 \sum_i N_i+\sum_i(\ell_i-1),
\]
with precisely the original core cycles. The zero-length option
also holds for arbitrary two-terminal uniformly prime factors.
\end{corollary}
\begin{proof}
For $t$ factors and prescribed first label $a$, set
\[
 a_1=a,\qquad a_{i+1}=a_i+N_i-1+\ell_i\quad(1\le i<t).
\]
Give factor $i$ the interval $[a_i,a_i+N_i-1]$. When $\ell_i=0$,
the shared label belongs to the identified vertex in both labelings.
Since $N_i\ge2$, the starts increase strictly, so even consecutive
zero links use distinct shared labels and nonadjacent intervals
are disjoint. For each positive link fill the gap consecutively as in
Theorem~\ref{thm:two-terminal-concat}. The final label is
\[
 a_t+N_t-1=a+\sum_{i=1}^t N_i+\sum_{i=1}^{t-1}(\ell_i-1)-1,
\]
as required. A single identification or bridge path creates no cycle.
\end{proof}

\renewcommand{\partroadmap}{%
\label{nav:part:templates}\label{nav:part:dyadic}\label{nav:part:parity}
  \begin{minipage}{0.83\textwidth}
  \centering
  {\small\sffamily\bfseries\color{CoverTeal} Chapters in this part\par}
  \vspace{8pt}
  \renewcommand{\arraystretch}{1.02}
  \begin{tabular}{@{}>{\color{CoverTeal}\bfseries}r p{0.70\textwidth}@{}}
\ref{nav:chap:templates} & \hyperref[nav:chap:templates]{Template complexity and modular coverings} \\[3pt]
\ref{nav:chap:dyadic} & \hyperref[nav:chap:dyadic]{Dyadic embeddings and parity templates} \\[3pt]
  \end{tabular}
  \end{minipage}}
\part{Templates and dyadic embeddings}

\chapter{Template complexity and modular coverings}\label{nav:chap:templates}

\section{Chromatic restrictions and two-template constructions}\label{nav:sec:template-chromatic}

\begin{theorem}[Chromatic lower bound for template complexity]
\label{uni:thm:template-chromatic}
For every nonempty uniformly prime graph $G$,
\[
 \tau(G)\ge \left\lceil\prod_{\substack{p<\chi(G)\\p\text{ prime}}}
 \frac{p}{p-1}\right\rceil.
\]
In particular, the same bound holds with $\omega(G)$ in place of
$\chi(G)$.
\end{theorem}
\begin{proof}
Put $r=\chi(G)$ and $Q=\prod_{p<r,\ p\text{ prime}}p$, with the
empty product interpreted as $1$. Fix an offset template $s$.
For each prime $p<r$, the assignment $v\mapsto s(v)\bmod p$
cannot be a proper coloring. Thus there is an edge $uv$ with
$s(u)\equiv s(v)\pmod p$. The template is invalid whenever
$a\equiv-s(u)\pmod p$, since both endpoint labels are then divisible
by $p$. By the Chinese remainder theorem, at most
$\prod_{p<r,\ p\text{ prime}}(p-1)$ residue classes modulo $Q$ can contain a starting
integer at which this template is valid. If $k$ templates cover
all positive starting integers, their allowed residue classes must
cover all $Q$ classes. Hence $Q\le k\prod_{p<r,\ p\text{ prime}}(p-1)$, proving the
bound. The clique version follows from $\omega(G)\le\chi(G)$.
\end{proof}

\begin{corollary}\label{uni:cor:template-mertens}
Along any sequence of uniformly prime graphs with $\chi(G)\to\infty$,
\[
 \tau(G)\ge (e^\gamma-o(1))\log\chi(G),
\]
where $\gamma$ is the Euler--Mascheroni constant. In particular,
template complexity is unbounded on connected uniformly prime graphs.
\end{corollary}
\begin{proof}
Mertens' product theorem (see, for example,~\cite{tree:RosserSchoenfeld1962})
gives $\prod_{p<x,\ p\text{ prime}}(1-1/p)^{-1}\sim e^\gamma\log x$ as $x\to\infty$.
Apply Theorem~\ref{uni:thm:template-chromatic}. The universal induced
embedding theorem proved above supplies connected uniformly prime graphs
containing complete graphs of arbitrarily large order, so their chromatic
numbers are unbounded.
\end{proof}

\begin{theorem}\label{uni:thm:template-two}
Let $H_n$ be a graph of order $n\ge3$ with an ordering
$v_0,\ldots,v_{n-1}$ in which every edge joins indices whose
positive difference is a power of two.  For $h\ge1$, let $G_{n,h}$
be obtained by attaching a pendant path of length $2^h-1$ to
every vertex of $H_n$.  If $H_n$ contains a cycle, then
\[
 \tau(G_{n,h})=2.
\]
\end{theorem}
\begin{proof}
Write $L=2^h$.  Partition any labeling interval of length $nL$
into consecutive blocks
$B_i=\{a+iL,\ldots,a+(i+1)L-1\}$.  When $a$ is odd,
assign the first label of $B_i$ to $v_i$ and the remaining labels
in increasing order along its attached path.  When $a$ is even,
assign the last label of $B_i$ to $v_i$ and the remaining labels
in decreasing order along its attached path.  These are two fixed
offset templates.  All edges on attached paths join consecutive
integers.  Backbone labels are odd and their differences across
edges are powers of two, so their gcds equal $1$.  Thus
$\tau(G_{n,h})\le2$.  Since $H_n$ contains a cycle, $G_{n,h}$
is not a linear forest; Proposition~\ref{uni:prop:template-one}
gives $\tau(G_{n,h})>1$.
\end{proof}

\begin{corollary}
For every $n\ge3$ and $h\ge1$, attaching a pendant path of length
$2^h-1$ to each vertex of $P_n^2$ produces a graph of order
$n2^h$ with template complexity $2$.
\end{corollary}
\begin{proof}
In the natural vertex ordering of $P_n^2$, edge-index differences
are $1$ or $2$, and $P_n^2$ contains a triangle.
Apply Theorem~\ref{uni:thm:template-two}.
\end{proof}

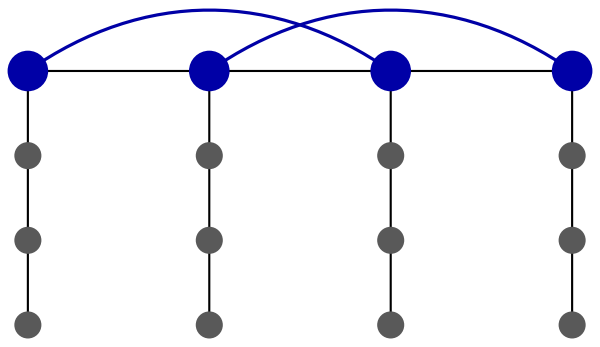
\begin{figure}[!htbp]
\centering
\begin{tikzpicture}[x=1cm,y=1cm,font=\small,dot/.style={circle,fill=black,inner sep=2pt},core/.style={circle,fill=blue!65!black,inner sep=2.7pt},leaf/.style={circle,fill=black!65,inner sep=1.8pt},term/.style={circle,fill=teal!70!black,inner sep=2.8pt},num/.style={circle,draw,fill=white,inner sep=1.5pt,minimum size=5.5mm},numblue/.style={num,draw=blue!70!black,fill=blue!9},numred/.style={num,draw=red!65!black,fill=red!8},boxnode/.style={rectangle,rounded corners=2pt,draw,fill=white,inner sep=3pt},blue/.style={blue!65!black,semithick},light/.style={black!60},red/.style={red!65!black,semithick}]
\coordinate (p0) at (0.000,0.000);
\coordinate (p1) at (1.200,0.000);
\coordinate (p2) at (2.400,0.000);
\coordinate (p3) at (3.600,0.000);
\coordinate (f0v0) at (0.000,-0.560);
\coordinate (f0v1) at (0.000,-1.120);
\coordinate (f0v2) at (0.000,-1.680);
\coordinate (f1v0) at (1.200,-0.560);
\coordinate (f1v1) at (1.200,-1.120);
\coordinate (f1v2) at (1.200,-1.680);
\coordinate (f2v0) at (2.400,-0.560);
\coordinate (f2v1) at (2.400,-1.120);
\coordinate (f2v2) at (2.400,-1.680);
\coordinate (f3v0) at (3.600,-0.560);
\coordinate (f3v1) at (3.600,-1.120);
\coordinate (f3v2) at (3.600,-1.680);
\draw (p0)--(p1);
\draw (p1)--(p2);
\draw (p2)--(p3);
\draw[blue] (p0) to[bend left=35] (p2);
\draw[blue] (p1) to[bend left=35] (p3);
\draw (p0)--(f0v0);
\draw (f0v0)--(f0v1);
\draw (f0v1)--(f0v2);
\draw (p1)--(f1v0);
\draw (f1v0)--(f1v1);
\draw (f1v1)--(f1v2);
\draw (p2)--(f2v0);
\draw (f2v0)--(f2v1);
\draw (f2v1)--(f2v2);
\draw (p3)--(f3v0);
\draw (f3v0)--(f3v1);
\draw (f3v1)--(f3v2);
\node[core] at (p0) {};
\node[core] at (p1) {};
\node[core] at (p2) {};
\node[core] at (p3) {};
\node[leaf] at (f0v0) {};
\node[leaf] at (f0v1) {};
\node[leaf] at (f0v2) {};
\node[leaf] at (f1v0) {};
\node[leaf] at (f1v1) {};
\node[leaf] at (f1v2) {};
\node[leaf] at (f2v0) {};
\node[leaf] at (f2v1) {};
\node[leaf] at (f2v2) {};
\node[leaf] at (f3v0) {};
\node[leaf] at (f3v1) {};
\node[leaf] at (f3v2) {};
\end{tikzpicture}
\caption[The decorated path square $P_4^2$]{The square $P_4^2$ with length-three pendant paths ($h=2$) attached to each vertex. The backbone has index differences one or two; the added paths each have three edges.}
\label{fig:path-power-extensions}
\end{figure}

\section{Prime supports of minimal template covers}\label{nav:sec:prime-support}
\label{sec:template-prime-support}
\begin{definition}[Prime support and forbidden residues of a template]\label{def:prime-support}
For an offset template $s$ on a graph of order $N$, define its \emph{prime support} as the set of primes dividing at least one positive edge difference $|s(u)-s(v)|$, $uv\in E(G)$. For a prime $p<N$ define the forbidden offset-residue set
\[
 R_p(s)=\{s(u)\bmod p:uv\in E(G),\ s(u)\equiv s(v)\pmod p\}.
\]
Thus $p$ belongs to the prime support of $s$ if and only if $R_p(s)$ is nonempty. The template is valid at $a$ precisely when $-a\bmod p\notin R_p(s)$ for every prime $p<N$.
\end{definition}

The following argument is a finite-product version of the matching proof of Tarsi's lemma on minimally unsatisfiable formulas (cf.~\cite{AharoniLinial1986,Kullmann2011}). In contrast to Boolean variables, here the coordinate for a prime $p$ takes $p$ possible values, and a forbidden set may comprise several of these values.

\begin{theorem}[Global prime-support bound]\label{thm:template-support}
Let $s_1,\ldots,s_k$ be an inclusion-minimal collection of offset templates covering every positive starting integer. Then the union $S$ of their prime supports satisfies
\[
 |S|\le k-1.
\]
In particular, every uniformly prime graph with $\tau(G)=k$ has a covering collection of $k$ templates in which all edge differences have prime factors in a single set of at most $k-1$ primes.
\end{theorem}
\begin{proof}
By the Chinese remainder theorem the vectors $(-a\bmod p)_{p\in S}$ range over the full product $\prod_{p\in S}\mathbb Z/p\mathbb Z$. The requirement that $s_i$ be invalid is a condition of the form
\[
 \bigvee_{p\in S}\bigl(x_p\in R_p(s_i)\bigr).
\]
The conjunction of these $k$ conditions is unsatisfiable, because the templates cover all starts. Every proper subcollection of the conditions is satisfiable, by inclusion-minimality of the cover.

Form a bipartite graph with the $k$ templates on the left and the primes of $S$ on the right, joining $s_i$ to $p$ when $R_p(s_i)\ne\varnothing$. There is no matching saturating the templates: if such a matching existed, one could independently choose a forbidden residue for each template at its matched prime, making all templates invalid simultaneously.

By Hall's theorem there is a set $C$ of templates with $|N(C)|<|C|$, where $N(C)$ denotes its prime neighborhood. Choose such a set maximal by inclusion. If $C$ were proper, the invalidity conditions for the templates in $C$ could be satisfied by assigning residues at primes in $N(C)$. For any set $D$ of templates outside $C$, maximality implies $|N(D)\setminus N(C)|\ge|D|$; otherwise $C\cup D$ would also violate Hall's condition. Hence there is a matching saturating all templates outside $C$ using primes outside $N(C)$. Assigning forbidden residues at these matched primes does not alter the satisfaction of the conditions in $C$, and would make every template invalid. This contradicts the covering property. Consequently $C$ is the full template set, and $|S|=|N(C)|<k$.
\end{proof}

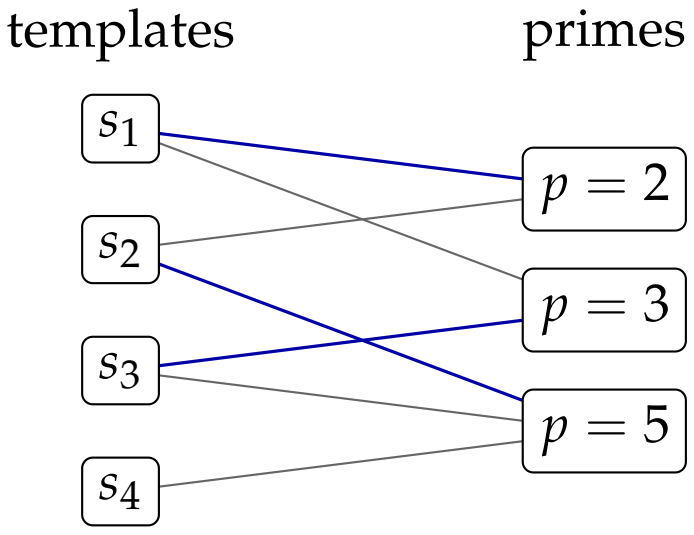
\begin{figure}[!htbp]
\centering
\begin{tikzpicture}[x=1cm,y=1cm,font=\small,dot/.style={circle,fill=black,inner sep=2pt},core/.style={circle,fill=blue!65!black,inner sep=2.7pt},leaf/.style={circle,fill=black!65,inner sep=1.8pt},term/.style={circle,fill=teal!70!black,inner sep=2.8pt},num/.style={circle,draw,fill=white,inner sep=1.5pt,minimum size=5.5mm},numblue/.style={num,draw=blue!70!black,fill=blue!9},numred/.style={num,draw=red!65!black,fill=red!8},boxnode/.style={rectangle,rounded corners=2pt,draw,fill=white,inner sep=3pt},blue/.style={blue!65!black,semithick},light/.style={black!60},red/.style={red!65!black,semithick}]
\coordinate (t0) at (0.000,1.300);
\coordinate (t1) at (0.000,0.500);
\coordinate (t2) at (0.000,-0.300);
\coordinate (t3) at (0.000,-1.100);
\coordinate (p0) at (3.200,0.900);
\coordinate (p1) at (3.200,0.100);
\coordinate (p2) at (3.200,-0.700);
\draw[blue] (t0)--(p0);
\draw[light] (t0)--(p1);
\draw[light] (t1)--(p0);
\draw[blue] (t1)--(p2);
\draw[blue] (t2)--(p1);
\draw[light] (t2)--(p2);
\draw[light] (t3)--(p2);
\node[boxnode] at (t0) {$s_1$};
\node[boxnode] at (t1) {$s_2$};
\node[boxnode] at (t2) {$s_3$};
\node[boxnode] at (t3) {$s_4$};
\node[boxnode] at (p0) {$p=2$};
\node[boxnode] at (p1) {$p=3$};
\node[boxnode] at (p2) {$p=5$};
\node at (0.000,1.920) {templates};
\node at (3.200,1.920) {primes};
\end{tikzpicture}
\caption[Template--prime incidence graph]{An example of a template--prime incidence graph with four templates and three supporting primes. A line records a nonempty forbidden-residue set. A matching can saturate three templates (blue edges), but cannot saturate all four.}
\label{fig:template-prime-incidence}
\end{figure}

\begin{corollary}[Chromatic and two-template consequences]\label{cor:template-support-chromatic}
For a nonempty uniformly prime graph $G$,
\[
 \tau(G)\ge 1+\pi(\chi(G)-1),\qquad \chi(G)\le p_{\tau(G)},
\]
where $p_j$ is the $j$th prime and $\pi(x)$ counts primes not exceeding $x$. In particular, every uniformly prime graph with template complexity two is $3$-colorable. Moreover, if such a graph is not bipartite, it admits one fixed template for all even starts and another for all odd starts.
\end{corollary}
\begin{proof}
If $p<\chi(G)$ is prime, no template gives a proper coloring of $G$ by its offsets modulo $p$, so $p$ belongs to every template's prime support. The first inequality follows from Theorem~\ref{thm:template-support}. The second follows either by rearranging the first inequality or by coloring with a prime absent from the support among the first $\tau(G)$ primes. If $\tau(G)=2$, the support of a minimal cover consists of exactly one prime $p$ (the empty support would give template complexity one). If $p$ is odd, each edge difference is odd (including difference one), so coloring by offset parity proves bipartiteness. Otherwise $p=2$. Both templates have nonempty forbidden residue sets and each must be valid somewhere by minimality; each therefore forbids exactly one residue modulo two. To cover all starts the two forbidden residues must be distinct. Thus one template works for each starting parity.
\end{proof}

In particular, as $\chi(G)\to\infty$, the prime number theorem strengthens Corollary~\ref{uni:cor:template-mertens} to the lower bound $(1-o(1))\chi(G)/\log\chi(G)$ for $\tau(G)$.

\subsection{Exact chromatic cost through total domination}

The chromatic obstruction from mandatory primes admits an exact formulation, including a converse construction. For a finite set $P$ of primes, write
\[
 X(P)=\mathop{\times}_{p\in P} K_p,
 \qquad d(P)=\gamma_t(X(P)),
\]
where $\times$ denotes the direct (categorical) graph product and $\gamma_t$ is the total domination number, i.e., the minimum number of vertices whose open neighborhoods cover all vertices. Thus two residue vectors are adjacent precisely when they differ in every coordinate. Equivalently, for $P\ne\varnothing$, $X(P)$ is the unitary Cayley graph on $\mathbb Z/\prod_{p\in P}p\mathbb Z$. Set $d(\varnothing)=1$ by convention for the empty residue product. The domination parameters of these products and their relation to Jacobsthal's function are established topics; see Meki\v{s}~\cite{Mekis2010Product}, Defant and Iyer~\cite{DefantIyer2018Product}, and Vemuri~\cite{Vemuri2020Product}. The connection below uses \emph{total} rather than ordinary domination, together with a realization by graph-labeling templates.

\begin{lemma}[A clique with singleton forbidden residues]\label{lem:reciprocal-clique}
For each integer $r\ge2$, put $L_r=\operatorname{lcm}(1,\ldots,r-1)$ and
\[
 A_r=\{0\}\cup\{L_r/i:1\le i\le r-1\}.
\]
All $r$ positions are distinct. Every positive difference of two positions has all its prime factors less than $r$. For every prime $p<r$ the only residue class modulo $p$ containing at least two positions is zero.
\end{lemma}
\begin{proof}
A difference involving zero is a divisor of $L_r$. For distinct positive positions, the difference is the positive integer $L_r|j-i|/(ij)$; its prime factors divide $L_r|j-i|$, and hence are less than $r$. For a prime $p<r$ let $e$ be the largest integer with $p^e\le r-1$. Then $v_p(L_r)=e$. The nonzero residues of positions from $A_r$ occur only for denominators $i=p^e j$ with $1\le j\le (r-1)/p^e<p$. Their residues are $(L_r/p^e)j^{-1}\pmod p$, which are nonzero and pairwise distinct. Because there are $r>p$ positions, some residue repeats, and it can only be zero.
\end{proof}

\begin{theorem}[Exact relaxed chromatic template complexity]\label{thm:relaxed-chromatic-domination}
For integers $r\ge2$ and $q\ge2$ let
\[
 P_{r,q}=\{p<r:\ p\text{ prime},\ p\nmid q\}.
\]
Among graphs of chromatic number at least $r$, the minimum of the relaxed template complexity $\tau^{(q)}$, defined in Chapter~\ref{nav:chap:two-terminal}, is exactly $d(P_{r,q})$. The minimum is attained by connected graphs with $\omega(G)=\chi(G)=r$ of arbitrarily large order. Moreover, without the connectivity requirement, equality is attained at every sufficiently large order.
\end{theorem}
\begin{proof}
For each $p\in P_{r,q}$ and each offset template $s$, the forbidden residue set $R_p(s)$ is nonempty: otherwise offset residues modulo $p$ would give a proper $p$-coloring. Select one element $c_p(s)\in R_p(s)$ for every such prime. Given any vector $x$ of residues in this product, realize $x_p=-a\pmod p$ for a positive start $a$ by the Chinese remainder theorem. If a template in the relaxed cover is valid there, $x_p\notin R_p(s)$ for every $p\in P_{r,q}$. In particular $x$ differs in every coordinate from $c(s)$. Thus the selected vectors form a total dominating set (duplicates may be removed), proving the lower bound; if the prime set is empty the bound is immediate.

For the upper bound write $Q=\prod_{p\in P_{r,q}}p$ and choose a minimum total dominating set of the residue product. Use its CRT representatives $t\in[0,Q-1]$ as shifts. In the empty case use simply $t=0$. Take a prime $\ell\mid q$ and choose any $M=\ell^h+1$ with $M\ge L_r+Q$. On the vertex set $[0,M-1]$ take the consecutive-position path together with the complete graph on $A_r$. Denote this connected graph by $H$. It has chromatic number exactly $r$: for $r\ge3$ color the clique with $r$ different colors, and interpolate along the gaps of the path, at each new vertex avoiding the previous color and, at the last vertex of a gap, the next prescribed color. The initial and final path portions cause no difficulty. For $r=2$, $A_2=\{0,1\}$ and $H$ is a path. The clique proves $\omega(H)=r$ as well.

For each CRT representative $t$ use the offset permutation
\[
 s_t(v)=(v+t)\bmod M\qquad (0\le v<M).
\]
A path edge has difference one or $M-1=\ell^h$, and any prime divisor in the latter case is ignored. No clique position wraps around because $L_r+t<M$. By Lemma~\ref{lem:reciprocal-clique}, the clique contributes precisely the forbidden singleton $\{t\bmod p\}$ for each $p\in P_{r,q}$, and no additional nonignored primes. Hence the validity set of the relaxed template is exactly the open neighborhood of the residue vector of $t$ in $X(P_{r,q})$, with arbitrary other starting residues. The chosen shifts cover all starts. Since $h$ is arbitrary above the size threshold, this gives arbitrarily large connected extremizers. Adding isolated vertices, labeled by consecutive extra offsets in every template, gives the final assertion. The lower bound ensures that these constructions have exactly the stated complexity.
\end{proof}

\begin{theorem}[Exact chromatic cost of uniform primality]\label{thm:chromatic-total-domination}
For $r\ge2$ define
\[
 P_r=\{p<r:\ p\text{ prime}\},\qquad C(r)=d(P_r).
\]
Then
\[
 \boxed{\displaystyle
 \min_{\substack{G\text{ uniformly prime}\\\chi(G)\ge r}}\tau(G)
 =\min_{\substack{G\text{ connected uniformly prime}\\\omega(G)=\chi(G)=r}}\tau(G)
 =C(r).}
\]
The connected minimum is attained at arbitrarily large even orders; the unrestricted minimum is attained at every sufficiently large order. In particular, for $r\ge3$, with $P_r^*=P_r\setminus\{2\}$,
\[
 C(r)=2d(P_r^*).
\]
For $r=2$ the value is one.
\end{theorem}
\begin{proof}
The selection argument in Theorem~\ref{thm:relaxed-chromatic-domination}, now using every prime less than $r$, gives the lower bound $\tau(G)\ge d(P_r)$. For $r\ge3$ the prime two belongs to $P_r$. In the product, a chosen vector with two-coordinate zero covers only vectors with two-coordinate one, and conversely. For each of the two slices the vectors in the opposite slice, projected onto the odd-prime coordinates, must form a total dominating set of $X(P_r^*)$. Conversely, a minimum such set replicated in each slice gives a cover. This proves $d(P_r)=2d(P_r^*)$, including the case $P_r^*=\varnothing$ where the product is $K_2$.

Now take the graph $H$ of Theorem~\ref{thm:relaxed-chromatic-domination} with $q=2$ and $\tau^{(2)}(H)=d(P_r^*)$. In its one-leaf corona $G$ retain the consecutive pairs of labels, always assigning their odd members to the original vertices and the even partners to the attached leaves. More precisely, for a start $a$ let $b$ be the odd member of the first pair, and use the original vertex labels $b+2s_t(v)$, with the remaining member of each pair assigned to the corresponding leaf. These are bijective, and the leaf edges are coprime because their labels are consecutive. Original edges have odd endpoints; an odd common divisor of two labels would correspond to a nonignored prime in the relaxed test at residue $-b/2$ modulo that prime. By the Chinese remainder theorem, the relaxed cover works for this vector of residues. For a fixed starting parity each chosen relaxed row produces one fixed offset template, so $\tau(G)\le2d(P_r^*)$. The corona is connected and retains the clique and chromatic number because the new vertices are leaves and $r\ge2$. Its order is arbitrarily large along the construction. Isolated padding again gives every sufficiently large unrestricted order. When $r=2$ any nontrivial path uses one template.
\end{proof}

\begin{corollary}[Exact small chromatic thresholds]\label{cor:template-chromatic-frontier}
For uniformly prime graphs of unrestricted order, or for connected uniformly prime graphs of unrestricted order, the largest possible chromatic number under the stated template budget is
\[
\begin{array}{c|rrrrrr}
 k&1&2,3&4,5&6\text{--}9&10\text{--}13&14,15\\ \hline
 \max_{\tau(G)\le k}\chi(G)&2&3&5&7&11&13.
\end{array}
\]
Each entry is attained at arbitrarily large orders by a connected graph containing a clique of that order.
\end{corollary}
\begin{proof}
We give the required elementary product-domination checks. In a product, each prescribed coordinate of a test vector invalidates every chosen center agreeing with it in that coordinate, and to disprove total domination it suffices to invalidate all centers. For the odd-prime sets $\varnothing$, $\{3\}$ and $\{3,5\}$ the values of $d$ are $1,2,3$: fewer centers can be invalidated by distinct coordinates (with $\{3\}$ use the sole coordinate), and the diagonal centers with entries $j\bmod p$ for $0\le j<d$ cover because each coordinate invalidates at most one center.

For $\{3,5,7\}$, four centers can be invalidated by first invalidating at least two in the three-coordinate and then at most one remaining center per remaining coordinate. Five diagonal centers $0\le j<5$ cover, since the three-coordinate invalidates at most two and each other coordinate at most one. Hence $d=5$.

For $\{3,5,7,11\}$, among six centers, if a residue in the three-coordinate occurs at least three times, fix it and use the three remaining coordinates to invalidate all other centers. Otherwise each residue occurs exactly twice. Some residue in the five-coordinate occurs at least twice; choose two such centers and a disjoint pair in the three-coordinate (there are three disjoint pairs there). Fix these two residues and use the seven- and eleven-coordinates for the last two centers. Thus six centers cannot cover. This impossibility also holds for smaller sets, since duplicating rows cannot change coverage. Seven diagonal centers $0\le j<7$ do cover: in the three-coordinate the largest class is $\{0,3,6\}$, and the only two-element classes for the five-coordinate are $\{0,5\}$ and $\{1,6\}$, each meeting that largest class. Hence these two coordinates together invalidate at most four centers, and the final two coordinates at most two further centers. So $d=7$. On adding the prime thirteen, any seven centers can be invalidated by choosing a residue occurring at least three times in the three-coordinate and then using the remaining four coordinates. Adding more prime factors cannot decrease total domination, since projection of a total dominating set is total dominating. Thus no chromatic number at least fourteen can have fewer than sixteen templates. Theorem~\ref{thm:chromatic-total-domination} now gives all the table entries.
\end{proof}

\begin{corollary}[Linear versus logarithmic chromatic cost]\label{cor:chromatic-linear-template}
As $r\to\infty$,
\[
 (e^\gamma-o(1))r\le C(r)\le(e^\gamma+o(1))r\log r,
\]
where $\gamma$ is Euler's constant. In particular, along every sequence of uniformly prime graphs with unbounded chromatic number, $\tau(G)\ge(e^\gamma-o(1))\chi(G)$. This strengthens the order $\chi(G)/\log\chi(G)$ in Corollary~\ref{cor:template-support-chromatic}. More precise bounds or exact evaluations of the total domination numbers for primorials transfer immediately to the chromatic cost.
\end{corollary}
\begin{proof}
For the lower bound let $y=r/(\log r)^2$ and $m=|\{p:y<p<r\}|$. Suppose $k$ residue vectors totally dominate the full product of primes below $r$. Choose residues independently and uniformly at the primes at most $y$. The expected number of centers differing in every chosen coordinate is $k\prod_{p\le y}(1-1/p)$. If this quantity were at most $m$, some choices would leave at most $m$ centers, which we could invalidate by assigning each a distinct remaining prime and equating its residue to the center's residue. This would produce an undominated vector. Thus
\[
 k> m\prod_{p\le y}(1-1/p)^{-1}
   =(e^\gamma+o(1))r
\]
by the prime number theorem and Mertens' product theorem. The same leading lower bound already follows for ordinary domination from Vemuri~\cite[Corollary~2.2 of the preprint]{Vemuri2020Product}, which implies it for total domination. The argument here is included to give a direct elementary proof for the latter parameter.

For the upper bound put $Q=\prod_{p<r}p$, and $u=\prod_{p<r}(1-1/p)$. A uniformly random center is adjacent to any fixed residue vector with probability $u$. With $k=\lceil(\log Q+1)/u\rceil$ independent random centers, the expected number of uncovered vertices is at most $Q(1-u)^k\le Qe^{-ku}<1$. Some choices therefore totally dominate; removing duplicates does not affect the cover. The prime number theorem gives $\log Q\sim r$ and Mertens gives $1/u\sim e^\gamma\log r$. Apply Theorem~\ref{thm:chromatic-total-domination}.
\end{proof}
The upper bound here is preliminary. Corollary~\ref{cor:sharp-robust-cost} removes the logarithmic loss, and Theorem~\ref{thm:chromatic-fixed-port} gives connected realization at every sufficiently large order.

For any graph $G$ let $\sigma(G)$ be the minimum size of the prime support of a single offset template, whether or not the template is valid for a starting integer. The global prime-support theorem gives $\sigma(G)\le\tau(G)-1$ when $G$ is uniformly prime.

\Needspace{5\baselineskip}
\begin{corollary}[Smooth-difference edge bound]\label{cor:template-smooth-edge}
For any graph $G$ of order $N$ with $\sigma(G)\le s$ and $s\ge1$,
\[
 |E(G)|\le \sum_{\substack{1\le d<N\\p\mid d\Rightarrow p\le p_s}}(N-d)
 \le N\Psi(N,p_s).
\]
In particular, if $G$ is uniformly prime and $\tau(G)\le k$ with $k\ge2$, then
\[
 |E(G)|\le \sum_{\substack{1\le d<N\\p\mid d\Rightarrow p\le p_{k-1}}}(N-d)
 \le N\Psi(N,p_{k-1}),
\]
where $\Psi(x,y)$ counts the positive integers at most $x$ all of whose prime factors are at most $y$. In particular, for every fixed $k\ge1$,
\[
 |E(G)|=O_k\bigl(N(\log N)^{k-1}\bigr).
\]
\end{corollary}
\begin{proof}
Take a template with prime-support size at most $s$. For each difference $d$ there are at most $N-d$ corresponding unordered pairs of offsets. Order its supporting primes increasingly and replace them by the first primes, retaining the exponent vector of each supported integer. This gives an injection into the positive $p_s$-smooth integers, never increasing the difference, hence the first bound. The special case for uniformly prime graphs follows from $\sigma(G)\le\tau(G)-1$. If the support is empty, every edge difference is one and the graph is a linear forest. For fixed $k\ge2$, the number of such integers at most $N$ is at most $(1+\lfloor\log_2 N\rfloor)^{k-1}$, by bounding each exponent separately. For $k=1$, the linear-forest characterization gives $|E(G)|\le N-1$.
\end{proof}

\subsection{Prime-support rigidity at the chromatic minimum}

The size of the prime support is constrained not only by the total number of templates but also by the number of templates already required by a prescribed set of primes. The following finite-product matching argument is a form of the matching-autarky principle in minimal unsatisfiability (cf.~\cite{AharoniLinial1986,Kullmann2011}); we give the argument for arbitrary coordinate subsets.

\begin{lemma}[Support elimination in an irredundant rectangular cover]\label{lem:template-support-elimination}
Let an inclusion-minimal collection of $k$ nonempty boxes cover a finite product of nonempty coordinate sets. Let $S$ be the coordinates in which at least one box has a proper factor. For $U\subseteq S$, write $I(U)$ for the indices of boxes with a proper factor at some coordinate in $U$. Then
\[
 |I(U)|\ge |U|+1\qquad(\varnothing\ne U\subseteq S).
\]
For any $P\subseteq S$, one can fix values on $S\setminus P$ that exclude at least $|S\setminus P|$ distinct boxes. The remaining boxes, projected onto $P$, cover the product on $P$.
\end{lemma}
\begin{proof}
Suppose $U$ is a nonempty inclusion-minimal set violating the displayed inequality. Every coordinate of $S$ is active, so if $|U|=1$ then $|I(U)|=1$. Otherwise, deleting any one coordinate leaves a nonempty proper subset whose neighborhood has size at least $|U|$. In either case $|I(U)|=|U|$, and Hall's condition holds on the coordinate side of the incidence graph restricted to $U$ and $I(U)$. Match these two sets bijectively. At each matched coordinate choose a value outside the factor of its matched box. This excludes all the boxes indexed by $I(U)$, while the other boxes have full factors on $U$. Covering the slice with these fixed values implies that the other boxes alone cover the original product, contrary to minimality. The expansion inequality follows.

Now apply Hall's theorem to the coordinates $S\setminus P$ and all boxes, obtaining a matching saturating those coordinates. At each such coordinate choose a value outside its matched box. On the resulting slice at least $|S\setminus P|$ distinct boxes are absent, and the surviving boxes cover the slice. Coordinates outside $S$ have full factors, so the projections of the survivors onto $P$ cover its product. This also holds when $S\setminus P$ is empty.
\end{proof}

\begin{theorem}[Chromatic excess and prime-support rigidity]\label{thm:chromatic-support-rigidity}
Let $G$ be uniformly prime with chromatic number at least $r\ge2$, and let $P_r=\{p:p\text{ prime},\ p<r\}$, $s_r=|P_r|=\pi(r-1)$ and $C(r)=d(P_r)$ as in Theorem~\ref{thm:chromatic-total-domination}. For every inclusion-minimal cover of $G$ by $k$ templates with global prime support $S$,
\[
 P_r\subseteq S,\qquad |S\setminus P_r|\le k-C(r).
\]
In particular, at the minimum complexity $\tau(G)=C(r)$ every minimum cover has precisely the mandatory support $P_r$.

If $r\ge3$, write $P_r^*=P_r\setminus\{2\}$ and $k_\epsilon$ for the minimum number of templates covering starts of parity $\epsilon$ ($\epsilon=0,1$). In every inclusion-minimal cover of one starting parity of size $j$, the union $S_\epsilon$ of its prime supports satisfies
\[
 |S_\epsilon\setminus P_r|\le j-d(P_r^*).
\]
Consequently
\[
 \boxed{\quad \sigma(G)\le s_r+
 \left\lfloor\frac{\tau(G)-C(r)}2\right\rfloor,\qquad
 \tau(G)\ge C(r)+2(\sigma(G)-s_r).\quad}
\]
\end{theorem}
\begin{proof}
For every $p<r$, offsets modulo $p$ cannot properly color $G$, so $R_p(s)$ is nonempty for every template $s$. Take the validity boxes $\prod_{p\in S}(\mathbb Z/p\mathbb Z\setminus R_p(s))$. The Chinese remainder theorem realizes every coordinate vector at a positive start. Apply Lemma~\ref{lem:template-support-elimination} with $P=P_r$. The projected surviving boxes on $P_r$ cover that product. Pick one forbidden residue at each mandatory prime for every survivor; its projected box is contained in the open neighborhood of the resulting vector in $X(P_r)$. Thus there are at least $C(r)$ survivors, and $k-|S\setminus P_r|\ge C(r)$. When $P_r$ is empty the one-point product needs one box, giving the same conclusion.

For $r\ge3$, prime two is mandatory for every template, and each template valid at some start works on at most one starting parity. Hence $\tau(G)=k_0+k_1$: every full cover splits into the two parity covers after removing templates valid nowhere, and the two minimum parity covers combine. In a minimal parity cover, the parity coordinate is fixed and all its boxes are nonempty. Apply the same elimination argument to its odd-prime product using $P_r^*$; the survivors need at least $d(P_r^*)$ boxes. This proves the one-parity inequality. Choose the smaller of the two minimum parity covers, so its size is at most $\lfloor\tau(G)/2\rfloor$. Each of its templates has support contained in $S_\epsilon$; in particular $\sigma(G)\le |S_\epsilon|\le s_r+\lfloor\tau(G)/2\rfloor-d(P_r^*)$. Since $C(r)=2d(P_r^*)$, this gives both boxed inequalities. All mandatory primes belong also to a template attaining $\sigma(G)$.
\end{proof}

\begin{corollary}[Chromatic-sensitive template edge bound]\label{cor:chromatic-template-edge}
For fixed integers $r\ge3$ and $k\ge C(r)$, every uniformly prime graph $G$ of order $N$ with $\chi(G)\ge r$ and $\tau(G)\le k$ has
\[
 |E(G)|=O_{r,k}\left(N(\log N)^{s_r+\lfloor(k-C(r))/2\rfloor}\right).
\]
In particular, the exponent at the exact chromatic minimum is $s_r$, which can be strictly smaller than both the unrestricted exponent $C(r)-1$ and the nonbipartite exponent $\lfloor C(r)/2\rfloor$.
\end{corollary}
\begin{proof}
Apply Theorem~\ref{thm:chromatic-support-rigidity} and the smooth-difference bound of Corollary~\ref{cor:template-smooth-edge}. The number of integers less than $N$ supported on at most $s$ primes is at most $(1+\lfloor\log_2 N\rfloor)^s$, uniformly over the primes.
\end{proof}

\subsection{Prescribed chromatic number without short cycles}

The reciprocal-clique construction provides the exact chromatic cost but places a clique in every extremizer. We show that the same minimum is attainable in graphs of growing girth and bounded maximum degree, even at every sufficiently large order. The crucial step is a fixed boundary port for an arithmetic transfer from smooth-difference graphs. In the following, the girth is the length of a shortest cycle, with value infinity for a forest.

\begin{theorem}[Fixed-port transfer at the minimum chromatic cost]\label{thm:chromatic-fixed-port}
Fix $r\ge3$ and set $P=P_r$, $Q=\prod_{p\in P\setminus\{2\}}p$, and $C(r)=d(P)$ as in Theorem~\ref{thm:chromatic-total-domination}. There is a positive integer $L=L_r'$ supported on $P$ with the following property. Suppose $F$ is a connected graph with vertex set $[0,m-1]$, chromatic number $r$, and every positive edge difference supported on $P$. For every integer $N\ge2Lm$ there is a connected uniformly prime graph $G$ of order $N$ containing $F$ as an induced subgraph, such that
\[
 \boxed{\quad
 \chi(G)=r,\qquad \tau(G)=C(r),\qquad
 \alpha(G)=\lceil N/2\rceil,\qquad
 \operatorname{girth}(G)=\operatorname{girth}(F).\quad}
\]
In fact every edge of $G$ outside the indicated copy of $F$ is in a tree attached to one of its vertices. In particular $\omega(G)=\omega(F)$,
$\Delta(G)\le\max\{\Delta(F)+3,6\}$, and
$|E(G)|=N-m+|E(F)|$.
\end{theorem}
\begin{proof}
First construct bit permutations with a fixed final offset and a root that can be sent to every residue modulo $Q$. If $Q>1$, let $d_0$ be the multiplicative order of two modulo $Q$, put $w=Q-1$, and take $h=(w-1)d_0+2$, $M=2^h$. Here $d_0\ge2$, so the bit positions
\[
 jd_0,\quad jd_0+1\qquad (0\le j<w)
\]
are pairwise distinct and lie in $[0,h-1]$. Take $z_*=\sum_{j=0}^{w-1}2^{jd_0}$, whose Hamming weight is $w$. For every $0\le c<Q$ there is a unique $k\in[0,w]$ with $w+k\equiv c\pmod Q$. Let $\pi_c$ exchange the first $k$ pairs of bit positions above, leaving all other positions unchanged. Its image of $z_*$ has residue $w+k=c\pmod Q$, since the paired bit weights are respectively one and two modulo $Q$. Each permutation fixes the all-ones string, of integer value $M-1$. If $Q=1$, take $M=2$, $h=1$, $z_*=0$ and $\pi_0$ the identity. In both cases $z_*\ne M-1$. Put $L=QM$.

Make a fixed tree block on the vertices
\[
 (a,z),\qquad 0\le a<Q,\quad 0\le z<M.
\]
Within every layer $a$ take the edges of a Gray-code Hamiltonian path of the $h$-cube; such a path is obtained inductively by listing the $(h-1)$-bit path forward in one half and backward in the other. Join successive layers at the vertices with $z=M-1$. The block is a tree, since the layer paths are connected by a path of bridges. Its root is $(0,z_*)$, and its boundary port is $(Q-1,M-1)$, distinct from the root. Its maximum degree is at most four; the root has degree at most two. For any residue $c\bmod Q$, the block's local offset permutation is
\[
 s_c(a,z)=Ma+\pi_c(z),
\]
where the permuted bit string is read as an integer. Every layer edge retains a power-of-two difference, and every edge between layers has difference $M$. The root has offset congruent to $c\bmod Q$, whereas the port always has offset $L-1$.

Use $m$ such blocks, joining their roots by precisely the edges of $F$, with block $i$ corresponding to vertex $i$. Call the resulting core $J$. It is connected, contains the root graph $F$ induced, and the rest consists of attached trees. On its $Lm$ vertices use the relaxed offset permutation
\[
 iL+s_c(a,z).
\]
All edges within blocks have power-of-two differences. Root edges have differences $L|i-j|$, supported on $P$, and their endpoints have residue $c$ modulo every odd prime in $P$.

Choose the $d(P\setminus\{2\})$ CRT representatives $c\bmod Q$ of a minimum total dominating set in the odd-prime product (use $c=0$ for the empty product). The resulting relaxed templates cover all residues at these primes: for a residue vector there is a representative differing in every coordinate, and no other odd prime can divide any edge difference. More explicitly, form the one-leaf corona of $J$. For any start $u$, let $b$ be the first odd member of the first consecutive pair. Assign the original vertices the odd labels $b+2(iL+s_c(a,z))$, and attach their even partners as leaf labels. All core labels are odd. Choose $c$ from the total dominating set so that $c\not\equiv-b/2\pmod p$ for every odd $p\in P$. The displayed edge differences and residues show that all edges are coprime. Leaf edges have difference one. For either starting parity and each chosen $c$, this is a fixed offset permutation. By Theorem~\ref{thm:chromatic-total-domination}, the number of rows $2d(P\setminus\{2\})=C(r)$ is the minimum possible, since the root graph is $r$-chromatic. The attached trees and leaves do not increase chromatic number.

It remains to realize every larger order with these same rows. The core port in the last block always receives the odd member of the last consecutive pair, regardless of the chosen representative. Attach a plain path of length $N-2Lm$ to that port and assign the new vertices the consecutive labels following the original interval of length $2Lm$. The first attaching edge has difference one if $u$ is even, and difference two with odd endpoints if $u$ is odd. Thus no new row is needed, even for odd increments. All added edges have the required coprimality. The original root graph is unchanged, and every other edge belongs to an attached tree, proving the claims concerning cliques, cycles and edge count. A core root has degree at most $\Delta(F)+2$ before the corona, and at most $\Delta(F)+3$ after it. Nonroot core vertices have degree at most four before, at most five after the corona; the final port gains at most one further edge. New path vertices have degree at most two. Finally the $Lm$ corona pairs and the remaining path give the upper bound $Lm+\lceil(N-2Lm)/2\rceil$ for the independence number. Take all corona leaves and alternate vertices of the new path to attain it. This proves the theorem.
\end{proof}

The supplementary program \nolinkurl{verify_chromatic_fixed_port.py} checks bit permutations on 6855 cube edges, and 1180996 graph edges in 1174 finite transferred labelings, including residual paths of both parities. It also checks 3235 distinct reciprocal cliques used in the next argument. These finite checks are independent of the asymptotic proofs.

We next construct suitable root graphs. The argument uses the classical idea of random sparsification and deletion of short cycles going back to Erd\H{o}s~\cite{Erdos1959GraphProbability}, but starts from a sparse arithmetic host, and must retain chromatic number despite edge deletion and a maximum-degree restriction.

\begin{lemma}[Color-resilient smooth-difference graphs]\label{lem:chromatic-resilient-smooth}
Fix $r\ge3$, write $s=|P_r|$, and put $D_m=2(1+\lfloor\log_2 m\rfloor)^s$ for $m\ge2$. There is a constant $\beta_r>0$ such that for every sufficiently large $m$ there is an $r$-colorable graph $B_m$ on $[0,m-1]$ with maximum degree at most $D_m$ and with every positive edge difference supported on $P_r$, for which every assignment of $r-1$ colors has at least $\beta_r m D_m$ monochromatic edges. Moreover $B_m$ contains $K_r$.
\end{lemma}
\begin{proof}
Consider the graph on $[0,m-1]$ with all positive differences supported on $P_r$. Each exponent in such a difference is at most $\lfloor\log_2 m\rfloor$, so its maximum degree is at most $D_m$. Let $A_r$ and $L_r$ be the reciprocal clique positions and their maximum from Lemma~\ref{lem:reciprocal-clique}. The sets
\[
 x+tA_r,\qquad 1\le t\le m/(2L_r),\quad t\text{ supported on }P_r,
 \quad 0\le x<m-L_rt,
\]
are distinct $r$-cliques of this graph: their smallest and largest positions uniquely determine $x,t$. There are $\Omega_r(mD_m)$ of them. Indeed a positive constant multiple of $(\log m)^s$ supported numbers $t$ are obtained by bounding each prime exponent by $\lfloor\log(m/(2L_r))/(s\log(\max P_r))\rfloor$, and each such $t$ permits at least $m/2$ translations. Each edge belongs to at most $\binom r2$ of these cliques, since a choice of the two positions in $A_r$ uniquely determines the dilation and translation producing that edge.

Assign $r$ colors independently and uniformly to the $m$ vertices. Each of the listed cliques has probability $r!/r^r$ of having distinct colors, so some coloring has $\Omega_r(mD_m)$ such rainbow cliques. Retain only edges between distinct colors, obtaining $B_m$. Every rainbow clique survives. In every assignment of $r-1$ colors each such clique contains a monochromatic edge. Since the multiplicity of each edge in the clique list is at most $\binom r2$, there are at least $\beta_r mD_m$ distinct monochromatic edges for some fixed $\beta_r>0$. The surviving cliques also guarantee the last assertion.
\end{proof}

\begin{lemma}[Sparse high-girth smooth-difference root graphs]\label{lem:chromatic-smooth-high-girth}
For each fixed $r\ge3$ there exist positive constants $c_r$ and $B_r$ such that for every sufficiently large $m$ there is a connected graph $F_m$ on $[0,m-1]$ with all positive edge differences supported on $P_r$ and
\[
 \chi(F_m)=r,\qquad \Delta(F_m)\le B_r,qquad
 \operatorname{girth}(F_m)\ge c_r\log\log m.
\]
\end{lemma}
\begin{proof}
Take $B_m$ of Lemma~\ref{lem:chromatic-resilient-smooth}, abbreviating $D=D_m$ and $\beta=\beta_r$. Choose a fixed constant $A\ge2$ with $\beta A\ge16(1+\log(r-1))$. Retain edges independently with probability $A/D$ (which is less than one for large $m$), obtaining a spanning subgraph $J$. For a fixed $(r-1)$-color assignment, its retained monochromatic edge count is binomial with mean at least $\beta A m$. The binomial lower-tail bound gives probability at most $\exp(-\beta A m/8)$ of retaining fewer than $\beta A m/2$ such edges. There are $(r-1)^m$ assignments; the union bound shows that with probability $1-o(1)$ every one retains at least $\beta A m/2\ge8m$ monochromatic edges.

For $g_m=\lfloor\log D/(2\log A)\rfloor$, the expected number of cycles of lengths $3,\ldots,g_m-1$ in $J$ is at most
\[
 m\sum_{\ell=3}^{g_m-1}D^{\ell-1}(A/D)^\ell
 =\frac{m}{D}\sum_{\ell=3}^{g_m-1}A^\ell=O_A(m/\sqrt D)=o(m).
\]
The bound $mD^{\ell-1}$ follows by choosing a starting vertex and successive vertices of the cycle, disregarding the final return condition. The sum is valid also when $g_m$ is small, though only its unbounded regime is used.

To control maximum degree, take a fixed integer $b_r$ with $A^{b_r+1}/b_r!<1/16$, possible by factorial growth. For each vertex $v$, writing $X_v$ for its degree in $J$, the factorial-moment estimate gives
\[
 \mathbb E[X_v\mathbf 1_{X_v>b_r}]
 \le \frac{\mathbb E[(X_v)_{b_r+1}]}{b_r!}
 \le\frac{A^{b_r+1}}{b_r!}<1/16.
\]
The first inequality holds pointwise because $(x)_{b_r+1}\ge b_r!x$ when $x>b_r$, and the last uses the binomial degree distribution with at most $D$ trials and success probability $A/D$. Delete all edges at vertices whose degree in $J$ exceeds $b_r$, and one edge of each short cycle of $J$ not already broken. The number of deletions is bounded by the sum of the high-degree contributions and the short-cycle count, whose expectation is at most $m/16+o(m)$. Markov's inequality gives probability bounded away from zero of at most $m$ deletions; intersect this event with the simultaneous monochromatic-edge property. The resulting graph has maximum degree at most $b_r$, girth at least $g_m$, and cannot be colored with $r-1$ colors, since deleting at most $m$ edges cannot remove all of the at least $8m$ monochromatic edges for any such assignment. It remains $r$-colorable, as a subgraph of $B_m$.

For connectivity, contract each component to a vertex and consider the unit-difference edges of the original position path $0,1,\ldots,m-1$ between distinct components. Their quotient is connected. Lift a spanning tree of that quotient by adding its corresponding unit-difference edges. These are bridges in the new graph, so no cycle is introduced; each original position is incident with at most two new edges. Permuting colors independently in each successive component along the quotient tree gives a proper $r$-coloring of the connected graph (at each joining edge only one color is forbidden). The graph still contains an $r$-chromatic subgraph. This proves the claimed degree bound $B_r=b_r+2$, and $g_m\gg_r\log\log m$ since $D=2(1+\lfloor\log_2 m\rfloor)^s$ with $s\ge1$.
\end{proof}

\begin{theorem}[Optimal chromatic template cost at growing girth]\label{thm:chromatic-high-girth-minimum}
For every fixed $r\ge3$ there are constants $D_r,c_r>0$ such that for \emph{every} sufficiently large order $N$ there is a connected uniformly prime graph $G$ on $N$ vertices satisfying
\[
 \boxed{\quad
 \chi(G)=r,\qquad \tau(G)=C(r),\qquad \omega(G)=2,\qquad
 \Delta(G)\le D_r,\qquad
 \operatorname{girth}(G)\ge c_r\log\log N.\quad}
\]
Furthermore $\alpha(G)=\lceil N/2\rceil$, and for even $N$ the construction has a perfect matching. In particular, imposing triangle-freeness, any fixed girth lower bound, or bounded maximum degree with a sufficiently large bound depending only on $r$, does not increase the exact minimum chromatic template cost at large orders.
\end{theorem}
\begin{proof}
Choose $L$ from Theorem~\ref{thm:chromatic-fixed-port}, put $m=\lfloor N/(2L)\rfloor$, and apply Lemma~\ref{lem:chromatic-smooth-high-girth} at order $m$. Transfer its graph using Theorem~\ref{thm:chromatic-fixed-port} with the residual path length $N-2Lm$. Since $L$ depends only on $r$, $\log\log m\sim\log\log N$. The degree bound, exact chromatic and template parameters, and independence number follow from that theorem. The girth tends to infinity, so no triangle survives for large $N$ and the clique number equals two because the graph is connected and nontrivial. At even $N$, match the core vertices to their corona leaves and the even number of residual path vertices in consecutive pairs. The chromatic lower bound in Theorem~\ref{thm:chromatic-total-domination} still applies when girth or degree restrictions are imposed, proving exact minimality.
\end{proof}

For $r=3$ the same transfer gives linear girth: choose the odd cycle on $m=2^j+1$ consecutive indices, whose only nonunit edge difference is $2^j$, with $2^j+1$ maximal subject to $2Lm\le N$. It is $3$-chromatic and $\operatorname{girth}=m\gg N$ after transfer, with $\tau=2$ and bounded degree. For general $r\ge4$, no assertion is made that the rate $\log\log N$ is optimal, nor that $D_r$ is the smallest feasible degree bound. The construction proves that there is no positive template-complexity penalty for having a large chromatic number without short cycles, in contrast to the clique-containing extremizers used to obtain the original chromatic correspondence.

\begin{corollary}[Density with fixed girth and minimum templates]\label{cor:chromatic-girth-edge}
For fixed integers $r\ge3$ and $g\ge4$, and every sufficiently large $N$, there is a connected uniformly prime graph with $\chi=r$, $\tau=C(r)$ and girth at least $g$, having
\[
 |E(G)|=\Omega_{r,g}\!\left(N(\log N)^{\pi(r-1)/(g-2)}\right).
\]
The exponent is a sufficient lower bound, not asserted sharp.
\end{corollary}
\begin{proof}
Use the same resilient graph $B_m$, with $D=D_m$, $\beta=\beta_r$, but choose edge retention probability $q=aD^{-1+\delta}$, where $\delta=1/(g-2)$ and $a\in(0,1)$ is a sufficiently small constant. Each $(r-1)$-color assignment has at least $\beta a mD^\delta/2$ retained monochromatic edges with probability $1-o(1)$ simultaneously, by the same binomial tail and union bound, since $D^\delta\to\infty$. The expected number of cycles of length less than $g$ is at most
\[
 m\sum_{\ell=3}^{g-1}a^\ell D^{-1+\ell\delta}
 \le mD^\delta\sum_{\ell=3}^{g-1}a^\ell,
\]
using $(\ell-1)\delta\le1$. Choose $a$ so that the last sum is at most $\beta a/16$. With positive probability, the simultaneous monochromatic-edge bound holds and the number of short cycles is at most $\beta a mD^\delta/4$, by Markov's inequality. Delete one edge from each short cycle as necessary; every assignment still has at least $\beta a mD^\delta/4$ monochromatic edges. Thus the graph is $r$-chromatic, and has at least that many edges. Restore connectivity with the unit-difference bridge construction of Lemma~\ref{lem:chromatic-smooth-high-girth}, preserving girth and chromatic number. Apply Theorem~\ref{thm:chromatic-fixed-port} at $m=\lfloor N/(2L)\rfloor$ and use $D\asymp_r(\log m)^{\pi(r-1)}$. No maximum-degree bound independent of $N$ is claimed in this corollary.
\end{proof}

\begin{theorem}[Sharp edge scale at the minimum chromatic template cost]\label{thm:chromatic-minimum-edge}
For each fixed $r\ge2$, the maximum number of edges of an $N$-vertex uniformly prime graph satisfying $\chi(G)=r$ and $\tau(G)=C(r)$ is
\[
 \boxed{\ \Theta_r\bigl(N(\log N)^{\pi(r-1)}\bigr)\ }
 \qquad(N\to\infty).
\]
The same scale is attained by connected graphs with $\omega(G)=\chi(G)=r$ and $\tau(G)=C(r)$ at \emph{every} sufficiently large order.
\end{theorem}
\begin{proof}
For $r=2$, paths give the assertion since $C(2)=1$ and all one-template graphs are linear forests. For $r\ge3$ the upper bound is Corollary~\ref{cor:chromatic-template-edge}. Let $m=\lfloor N/(2L)\rfloor$ for $L$ from Theorem~\ref{thm:chromatic-fixed-port}. Lemma~\ref{lem:chromatic-resilient-smooth} produces an $r$-colorable smooth-difference graph with $\Omega_r(m(\log m)^{\pi(r-1)})$ edges, since its monochromatic-edge bound applies also to an assignment using only one color. It contains $K_r$. Restore connectivity by the same unit-difference bridges, permuting component colors along their joining tree, so $\omega=\chi=r$ persists. The fixed-port transfer preserves these parameters and all original edges, gives exactly $N$ vertices, and realizes the minimum template complexity. This removes the divisibility restriction of the earlier block construction.
\end{proof}

\section{Sharp chromatic cost and repeated coverage}\label{sec:repeat-chromatic}

For an integer $b\ge1$ let $\tau_b(G)$ be the minimum size of a set of distinct offset permutations giving at least $b$ valid permutations at every start, with value infinity if impossible. For a finite prime set $P$ let $d_b(P)$ be the minimum length of a \emph{list} of residue vectors such that each target differs in every coordinate from at least $b$ entries, counted with multiplicity. Thus $d_b(\varnothing)=b$. Distinct permutations may have the same residue data.

\begin{theorem}[Exact cost with template losses]\label{thm:repeat-port}
For $r\ge3$ the minimum of $\tau_b(G)$ over $\chi(G)\ge r$ is
\[
 C_b(r)=d_b(P_r)=2d_b(P_r\setminus\{2\}).
\]
For fixed $r,b$ this minimum is attained by connected graphs with $\omega=\chi=r$ at every sufficiently large order. In fact all conclusions of Theorem~\ref{thm:chromatic-fixed-port} hold with the additional equality $\tau_b(G)=C_b(r)$ if the block size may depend on $b$.
\end{theorem}
\begin{proof}
In each permutation and for each $p<r$, some edge has equal offsets modulo $p$, since otherwise the residues properly color the graph. Select one such residue per coordinate. A valid permutation must differ in these selected coordinates from the vector of negative starting residues. Every target occurs by CRT, giving the list lower bound. Separating targets by parity forces a full odd-coordinate list in each opposite parity slice, and duplicating an optimal list across the slices suffices.

An optimal odd-coordinate list uses each vector at most $b$ times, since further copies could be deleted. In the fixed-port construction append $2j$ new high bits to the cube coordinate $z$ of each vertex $(a,z)$, leaving the layer index $a$ unchanged, with $j=\lceil\log_2 b\rceil$, extending the root index by zeros. Use a Gray path in the enlarged cube and the new all-ones vertex for the bridges and port. With $M,L$ denoting the original sizes, the enlarged sizes are $M'=M4^j$ and $L'=L4^j$. Thus the construction works for every $N\ge 2mL4^j$. The enlarged block size $L'$ is still supported on $P_r$ and divisible by $Q$. Keep each old bit permutation on the low bits. On the new bits independently swap or retain each of $j$ disjoint pairs. These $2^j$ choices fix the root offset within its layer and the final port offset within the enlarged block is $L'-1$. They preserve power-of-two differences on cube edges and give distinct permutations, as witnessed by single-bit vertices.

Assign different choices to copies of each representative, using the same choice across blocks. Different representatives already differ at the root modulo $Q$. For either starting parity the odd labels in the corona now give at least $b$ successful rows by the odd-coordinate list condition at the target $-u'/2$, where $u'$ is the first odd label. The two parity families are disjoint by the parity of original vertex offsets. The final path still works for every row. The degree, independence, girth and edge arguments of Theorem~\ref{thm:chromatic-fixed-port} are unchanged. For ordinary complexity use an ordinary minimum list separately on this same graph. Taking $F=K_r$ on consecutive positions proves the order assertion.
\end{proof}

Aquila~\cite{AquilaUnitary} gives the asymptotic for total domination and a stronger simple-cycle covering result in the range of distinct neighbours. We give a self-contained argument for lists, allowing unbounded multiplicity even at fixed modulus. It uses the small-prime averaging and common digit ideas of that work. Two partitions of the rows suffice, one to bound deletions and the other to count occupied classes.

\begin{theorem}[Uniform list estimate]\label{thm:list-product-estimate}
Put $t=|P|$, $B=t+b$ and $D=\prod_{p\in P}(1-1/p)^{-1}$. Uniformly over all finite prime sets and positive integers $b$, as $B\to\infty$,
\[
 d_b(P)=BD\left(1+O((\log B)^{-1/4})\right).
\]
\end{theorem}
\begin{proof}
Write $\delta=(\log B)^{-1/4}$, $y=\lceil B\delta^2\rceil$ and $z=\lceil B/\delta\rceil$. Let $s$ count primes in $P$ below $y$ and $u=\prod_{p\in P,\,p<y}(1-1/p)$. For a list of length $k$, a uniform target on these small primes leaves on average $ku$ entries. Every such target must leave at least $t-s+b$ entries, since each remaining prime can eliminate one specified entry. Now $s\le y$ and
\[
 1\le uD\le \exp\left(2\sum_{p\in P,\,p\ge y}1/p\right)
 =1+O(\delta).
\]
Indeed the sum up to $z$ is at most $\pi(z)/y=O(\delta)$ by the prime number theorem, and the tail is at most $B/z$. This gives the lower bound.

Take $k=\lceil(1+100\delta)BD\rceil$ rows. In each small column give every row an independent uniform digit, independently across columns. Partition the rows as equally as possible into $y$ classes numbered from zero. At every prime $y\le p<z$ use the class number as digit. A target deletes at most $\pi(z)$ entire classes here. For large $B$, $\pi(z)\le4B\delta^3$, so the fraction deleted is at most
\[
 \pi(z)(1/y+1/k)\le8\delta.
\]
Use a second balanced partition of the original rows into $z$ classes (empty classes allowed), assigning their numbers at every $p\ge z$. The two partitions are fixed before any random choices.

Fix a small target and a set of at most $\pi(z)$ deleted middle classes before exposing the random digits. The count $2^y$ below overestimates the number of such sets. Among undeleted rows, retain each small-coordinate survivor independently with additional probability $1/(uD)$, so each row remains independently with probability $1/D$. This thinning is only for estimating failure. Let $X$ count second-partition classes with at least one remaining row. Its summands are independent since their row sets are disjoint. A class with $a$ undeleted rows contributes in expectation at least
\[
 a/D-\binom a2/D^2\ge (a/D)(1-k/(2zD)),
\]
since $a-1\le k/z$. Hence for sufficiently large $B$,
\[
 (1+60\delta)B\le (1-8\delta)(k/D)(1-k/(2zD))
 \le\mathbb E X\le k/D\le2B.
\]
The Chernoff lower-tail inequality gives $\Pr(X<B)\le\exp(-900B\delta^2)$. Under this coupling the occupied count before thinning is at least $X$ for every outcome. Hence the same failure bound holds before thinning for each fixed test. No independence between tests is required. There are at most $2^y\prod_{p<y}p\le\exp(6B\delta^2)$ choices to test by the prime number theorem. Thus one array works simultaneously. Each large column can remove at most one occupied class, leaving at least $B-t=b$ surviving rows for every full target.
\end{proof}

\begin{corollary}[Sharp chromatic cost]\label{cor:sharp-robust-cost}
Uniformly for $b\ge1$ as $r\to\infty$,
\[
 \boxed{\quad C_b(r)=(e^\gamma+o(1))(r+b\log r),\qquad C(r)\sim e^\gamma r.\quad}
\]
The largest chromatic number attainable with at most $k$ templates is asymptotic to $e^{-\gamma}k$, also under connectivity.
\end{corollary}
\begin{proof}
Apply the two preceding theorems with $t=\pi(r-1)\sim r/\log r$ and $D\sim e^\gamma\log r$ by Mertens' product theorem. Indeed, with $T=r/\log r$,
\[
 \sup_{b\ge1}\left|\frac{t+b}{T+b}-1\right|\le |t/T-1|\to0,
\]
and the list estimate is uniform since $B\ge t+1$. For inversion, $C(r)$ is nondecreasing by its minimum characterization. For each fixed $0<\epsilon<1$, put
\[
 r_-=\lfloor(1-\epsilon)e^{-\gamma}k\rfloor,\qquad
 r_+=\lceil(1+\epsilon)e^{-\gamma}k\rceil.
\]
Then $C(r_-)\le k<C(r_+)$ for all sufficiently large $k$, with connected realization at $r_-$ by Theorem~\ref{thm:repeat-port}.
\end{proof}

\begin{theorem}[Sharper uniform list estimate]\label{thm:sharper-list-product}
Under the hypotheses of Theorem~\ref{thm:list-product-estimate}, uniformly as $B=t+b\to\infty$,
\[
 d_b(P)=BD\left(1+O\left(\sqrt{\frac{\log\log B}{\log B}}\right)\right).
\]
\end{theorem}
\begin{proof}
We adapt the common-label construction of Aquila~\cite[Section~2.2]{AquilaUnitary} directly to lists. Repetitions are permitted, so there is no need to extract distinct vertices or to bound $b$ by the degree of a residue graph. The argument below also covers bounded $t$.

Write $H=\log B$, $\epsilon=\sqrt{\log H/H}$, $Y=B/H$ and $A=\lceil B/\epsilon\rceil$. The primes of $P$ at least $Y$ satisfy
\[
 S=\sum_{\substack{p\in P\\p\ge Y}}\frac1p=O(\epsilon^2).
\]
Indeed, split $[Y,BH]$ into $O(\log H)$ dyadic intervals. In each interval $[x,2x)$ the reciprocal sum is at most $\pi(2x)/x=O(1/H)$ since $\log x\ge H-\log H$. Above $BH$ there are at most $B$ terms, contributing at most $1/H$ in total. In particular $AS\le K\epsilon B$ for some absolute constant $K\ge1$ and all sufficiently large $B$.

Let $s$ count the primes of $P$ below $Y$, and put $u=\prod_{p\in P,\,p<Y}(1-1/p)$. Averaging over the small coordinates as in Theorem~\ref{thm:list-product-estimate} gives
\[
 d_b(P)\ge (B-s)/u\ge BD(1-1/H)\exp(-2S),
\]
since $s\le Y$ and $1\le uD\le\exp(2S)$. Thus the relative loss in this direction is only $O(\epsilon^2)$.

Take $k=\lceil(1+(K+6)\epsilon)B/u\rceil$ rows and distribute them as evenly as possible among labels $0,\ldots,A-1$. Give each row of label $\ell$ the digit $\ell\bmod p$ at every $p\in P$ with $p\ge Y$. On the small coordinates choose all digits independently and uniformly. For a fixed small target let $X$ count labels with at least one row differing from the target in every small coordinate. The label indicators are independent. Each label occurs at most $\lceil k/A\rceil$ times, so the two-term inclusion--exclusion estimate gives
\[
 ku(1-ku/(2A))\le\mu=\mathbb E X\le ku.
\]
For sufficiently large $B$, $ku\le2B$ and $ku/(2A)\le\epsilon$. Consequently $\mu\ge(1+(K+4)\epsilon)B$. By Chernoff's inequality the probability that $X<(1+K\epsilon)B$ is at most $\exp(-4\epsilon^2 B)$. There are at most $\prod_{p<Y}p\le\exp(2Y)$ small targets for large $B$. Since $\epsilon^2 B=Y\log H$, a single array works for all of them.

For every extension of a small target, a prime $p\ge Y$ in $P$ eliminates at most $\lceil A/p\rceil$ labels. Thus at most $t-s+AS$ labels are lost altogether. At least
\[
 (1+K\epsilon)B-(t-s+AS)\ge b+s\ge b
\]
occupied labels remain. Taking one surviving row from each gives the required multiplicity. Finally $1/u\le D$ implies $k\le BD(1+O(\epsilon))$, as desired.
\end{proof}

\chapter{Dyadic embeddings and parity templates}\label{nav:chap:dyadic}

\section{Dyadic distance embeddings and finite extensions}\label{nav:sec:dyadic-span}\label{sec:dyadic-span}
Integer distance graphs, their colorings and their arithmetic structure have been studied in~\cite{ChenChangHuang1997,KemnitzKolberg1998,KangMaharaj2010}. Here we use the distance set consisting of powers of two to characterize induced extensions with parity-dependent templates.

\begin{definition}[Parity extension cost, dyadic embeddings and span]\label{def:dyadic-span}
For a nonempty connected graph $G$ of order $n$, let $\mu_{\rm par}(G)$ be the minimum of $|V(H)|-n$ over connected induced extensions $H$ of $G$ admitting a fixed offset template for each starting parity. The minimum is infinity if no such extension exists. Let $\mathcal D$ be the graph on $\mathbb Z$ with edges at distances $2^j$, $j\ge0$. A dyadic embedding is an injection $\lambda:V(G)\to\mathbb Z$ taking edges to edges of $\mathcal D$; nonedges need not be preserved. Define the dyadic span $s_2(G)$ as the minimum of $\max\lambda-\min\lambda+1$ over such embeddings, or infinity if none exists.
\end{definition}

\begin{definition}[Dyadically orderable graphs]\label{def:dyadic-order}
Call a graph dyadically orderable if its vertices admit a bijective ordering by $0,\ldots,n-1$ in which every edge has index difference a power of two.
\end{definition}

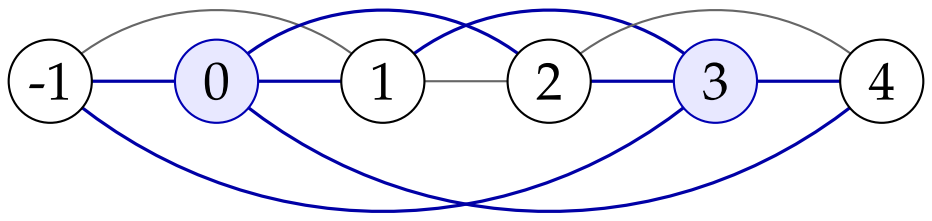
\begin{figure}[!htbp]
\centering
\begin{tikzpicture}[x=1cm,y=1cm,font=\small,dot/.style={circle,fill=black,inner sep=2pt},core/.style={circle,fill=blue!65!black,inner sep=2.7pt},leaf/.style={circle,fill=black!65,inner sep=1.8pt},term/.style={circle,fill=teal!70!black,inner sep=2.8pt},num/.style={circle,draw,fill=white,inner sep=1.5pt,minimum size=5.5mm},numblue/.style={num,draw=blue!70!black,fill=blue!9},numred/.style={num,draw=red!65!black,fill=red!8},boxnode/.style={rectangle,rounded corners=2pt,draw,fill=white,inner sep=3pt},blue/.style={blue!65!black,semithick},light/.style={black!60},red/.style={red!65!black,semithick}]
\coordinate (p0) at (0.000,0.000);
\coordinate (p1) at (1.100,0.000);
\coordinate (p2) at (2.200,0.000);
\coordinate (p3) at (3.300,0.000);
\coordinate (p4) at (4.400,0.000);
\coordinate (p5) at (5.500,0.000);
\draw[blue] (p0)--(p1);
\draw[light] (p0) to[bend left=47] (p2);
\draw[blue] (p0) to[bend left=-42] (p4);
\draw[blue] (p1)--(p2);
\draw[blue] (p1) to[bend left=47] (p3);
\draw[blue] (p1) to[bend left=-42] (p5);
\draw[light] (p2)--(p3);
\draw[blue] (p2) to[bend left=47] (p4);
\draw[blue] (p3)--(p4);
\draw[light] (p3) to[bend left=47] (p5);
\draw[blue] (p4)--(p5);
\node[num] at (p0) {-1};
\node[numblue] at (p1) {0};
\node[num] at (p2) {1};
\node[num] at (p3) {2};
\node[numblue] at (p4) {3};
\node[num] at (p5) {4};
\end{tikzpicture}
\caption[A window of the dyadic distance graph]{A finite window of the dyadic distance graph: vertices $-1,0,1,2,3,4$ with edges at distances one, two or four. Blue edges show that $0$ and $3$ have the four common neighbors $-1,1,2,4$.}
\label{fig:dyadic-distance-window}
\end{figure}

\begin{lemma}\label{lem:parity-difference}
In any fixed template valid for all starts of a given parity, every edge difference is a power of two, and every vertex receiving even labels has degree at most two.
\end{lemma}
\begin{proof}
If an odd prime $p$ divides an edge difference, the Chinese remainder theorem permits a positive start of the specified parity for which both endpoint labels are divisible by $p$. Thus every edge difference is a power of two. An even label cannot have an even neighbor, so its only possible neighbors have difference one. There are at most two such labels.
\end{proof}

\begin{theorem}[Characterization and span bounds]\label{thm:dyadic-span}
For a nonempty connected graph $G$ of order $n$, $\mu_{\rm par}(G)<\infty$ if and only if $G$ is isomorphic to a subgraph of $\mathcal D$. In the finite case,
\[
s_2(G)-n\le\mu_{\rm par}(G)\le2s_2(G)-n.
\]
\end{theorem}
\begin{proof}
Restricting a parity template of an extension of order $N$ gives a dyadic embedding of span at most $N$ by Lemma~\ref{lem:parity-difference}. Conversely, take a minimum-span embedding and translate its image into $[0,M-1]$, where $M=s_2(G)$. Begin with the embedded copy of $G$, retaining precisely its edges. Add missing integer positions one at a time by a consecutive-position edge from the current connected component to an unused position. Such an edge exists until every position is included, because the consecutive-position path is connected. The resulting graph $F$ is connected, dyadically orderable, and contains $G$ as an induced subgraph. For a starting integer $a$, let $\epsilon=0$ if $a$ is odd and $\epsilon=1$ otherwise. Label core position $i$ by $a+2i+\epsilon$ and its new leaf by $a+2i+1-\epsilon$. Core labels are odd and their edge differences are powers of two; leaf edges have difference one. This labels the corona of $F$ bijectively for each parity, giving an extension of order $2M$.
\end{proof}

\begin{corollary}\label{cor:dyadic-chromatic}
If $\chi(G)\ge4$, then $\mu_{\rm par}(G)=\infty$.
\end{corollary}
\begin{proof}
Residues modulo three properly color $\mathcal D$, since no power of two is divisible by three. The vertices $0,1,2$ form a triangle, so its chromatic number is exactly three. Apply Theorem~\ref{thm:dyadic-span}.
\end{proof}

\begin{corollary}
Every tree $T$ of order $n$ satisfies $s_2(T)\le2^{n-1}$ and $\mu_{\rm par}(T)\le2^n-n$.
\end{corollary}
\begin{proof}
Root $T$ and give its edges distinct exponents $0,\ldots,n-2$. Label each vertex by the sum of the corresponding powers of two on its root path. Distinct root paths have distinct edge sets, so binary uniqueness gives injectivity. Adjacent vertices differ by a single power of two. All sums lie between zero and $2^{n-1}-1$ (also for the singleton, with the empty sum). Apply Theorem~\ref{thm:dyadic-span}.
\end{proof}

\begin{proposition}[Separation of dyadic and unrestricted augmentation]\label{prop:dyadic-unrestricted-gap}
For the star $K_{1,m}$, $m\ge2$, the dyadic span is
\[
 s_2(K_{1,m})=
 \begin{cases}
 2^k+1,&m=2k,\\
 3\cdot2^{k-1}+1,&m=2k+1.
 \end{cases}
\]
Consequently $\mu_{\rm par}(K_{1,m})=\Theta(2^{m/2})$, whereas $\mu(K_{1,m})=O(m)$. Also, for every $m\ge5$,
\[
 \mu_{\rm par}(K_{2,m})=\infty,\qquad
 \mu(K_{2,m})=O(m).
\]
Thus the distinction between parity-template and unrestricted augmentation is already substantial for bipartite graphs and even for trees.
\end{proposition}
\begin{proof}
For the star translate the embedded center to zero. If $a$ leaves have positive labels and $b$ have negative labels, $a+b=m$, their span is at least
\[
 1+\mathbf1_{\{a>0\}}2^{a-1}
   +\mathbf1_{\{b>0\}}2^{b-1}.
\]
This bound is attained by taking the smallest available powers of two on each side. For $a,b\ge1$ the sum of the powers is minimized when $|a-b|\le1$, by moving one leaf from the larger side to the smaller side whenever the counts differ by at least two. A one-sided choice is no better: for $m=2$ it ties the balanced choice, and for $m\ge3$ it is larger. Substitution gives the displayed span formula. The bounds of Theorem~\ref{thm:dyadic-span} imply the exponential order for $\mu_{\rm par}$; Theorem~\ref{thm:cover-sensitive-extension} gives the linear unrestricted bound since a star has vertex-cover size one.

For the second assertion, two vertices of the dyadic distance graph have at most four common neighbors. Translate them to $0$ and $d>0$. Common neighbors outside $[0,d]$ correspond to positive representations $d=2^j-2^i$ with $j>i\ge0$, and each such representation gives precisely two exterior neighbors. There is at most one representation, since $i$ is the 2-adic valuation of $d$ and its odd part determines $j-i$. Interior common neighbors correspond to $d=2^i+2^j$. Binary uniqueness gives at most one unordered representation, contributing at most two interior neighbors (one when the powers coincide). Thus at most four distinct common neighbors are possible. In fact, $0$ and $3$ have the four common neighbors $-1,1,2,4$, so the bound is sharp. This excludes $K_{2,m}$ from dyadic embeddings when $m\ge5$, and Theorem~\ref{thm:dyadic-span} gives infinite parity augmentation. Its vertex-cover size is two, so Theorem~\ref{thm:cover-sensitive-extension} gives the linear unrestricted host order.
\end{proof}

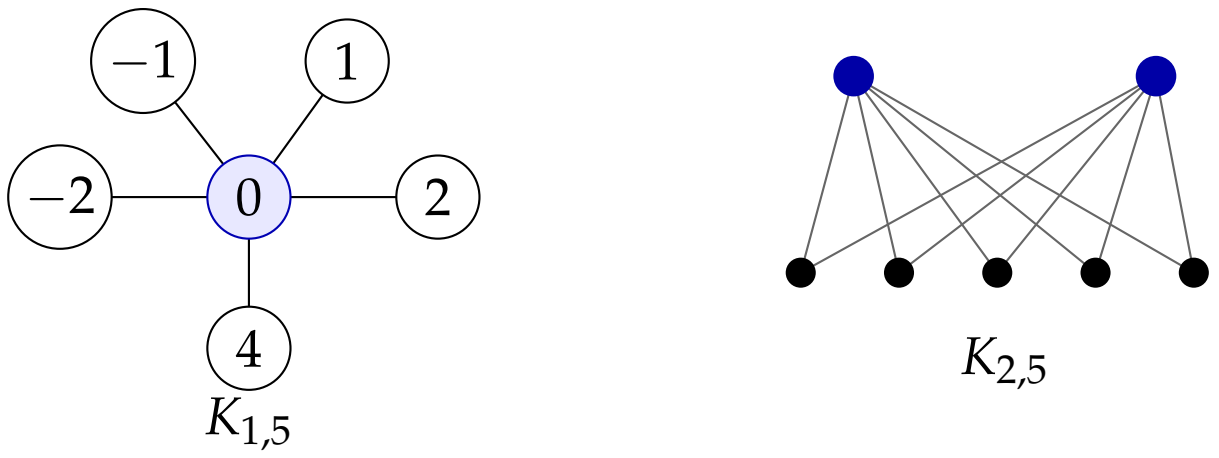
\begin{figure}[!htbp]
\centering
\begin{tikzpicture}[x=1cm,y=1cm,font=\small,dot/.style={circle,fill=black,inner sep=2pt},core/.style={circle,fill=blue!65!black,inner sep=2.7pt},leaf/.style={circle,fill=black!65,inner sep=1.8pt},term/.style={circle,fill=teal!70!black,inner sep=2.8pt},num/.style={circle,draw,fill=white,inner sep=1.5pt,minimum size=5.5mm},numblue/.style={num,draw=blue!70!black,fill=blue!9},numred/.style={num,draw=red!65!black,fill=red!8},boxnode/.style={rectangle,rounded corners=2pt,draw,fill=white,inner sep=3pt},blue/.style={blue!65!black,semithick},light/.style={black!60},red/.style={red!65!black,semithick}]
\coordinate (s) at (0.000,0.000);
\coordinate (x0) at (-1.250,0.000);
\coordinate (x1) at (-0.700,0.900);
\coordinate (x2) at (0.650,0.900);
\coordinate (x3) at (1.250,0.000);
\coordinate (x4) at (0.000,-1.000);
\coordinate (h0) at (4.000,0.800);
\coordinate (h1) at (6.000,0.800);
\coordinate (t0) at (3.650,-0.500);
\coordinate (t1) at (4.300,-0.500);
\coordinate (t2) at (4.950,-0.500);
\coordinate (t3) at (5.600,-0.500);
\coordinate (t4) at (6.250,-0.500);
\draw (s)--(x0);
\draw (s)--(x1);
\draw (s)--(x2);
\draw (s)--(x3);
\draw (s)--(x4);
\draw[light] (h0)--(t0);
\draw[light] (h0)--(t1);
\draw[light] (h0)--(t2);
\draw[light] (h0)--(t3);
\draw[light] (h0)--(t4);
\draw[light] (h1)--(t0);
\draw[light] (h1)--(t1);
\draw[light] (h1)--(t2);
\draw[light] (h1)--(t3);
\draw[light] (h1)--(t4);
\node[numblue] at (s) {$0$};
\node[num] at (x0) {$-2$};
\node[num] at (x1) {$-1$};
\node[num] at (x2) {$1$};
\node[num] at (x3) {$2$};
\node[num] at (x4) {$4$};
\node[core] at (h0) {};
\node[core] at (h1) {};
\node[dot] at (t0) {};
\node[dot] at (t1) {};
\node[dot] at (t2) {};
\node[dot] at (t3) {};
\node[dot] at (t4) {};
\node at (0.000,-1.500) {$K_{1,5}$};
\node at (5.000,-1.100) {$K_{2,5}$};
\end{tikzpicture}
\caption[Minimum-span star and forbidden biclique]{A minimum-span dyadic embedding of $K_{1,5}$ (left), with center zero and leaves $-2,-1,1,2,4$, and the forbidden dyadic subgraph $K_{2,5}$ (right), with five common neighbors of its two hubs.}
\label{fig:dyadic-star-biclique}
\end{figure}

\section{Optimal parity-template extensions}\label{nav:sec:parity-optimal}
\begin{proposition}[Branching obstruction]
Write $b(G)=|\{v:\deg_G(v)\ge3\}|$. Then $\mu_{\rm par}(G)\ge2b(G)-n$. If a parity-template extension is formed by attaching pendant paths with $T$ new vertices, and $S$ is the set of original degree-two vertices supporting an attached path, then $T\ge2b(G)+2|S|-n$.
\end{proposition}
\begin{proof}
Choose the starting parity having $\lfloor(n+T)/2\rfloor$ odd labels. By Lemma~\ref{lem:parity-difference}, every vertex of degree at least three must receive an odd label. All original branching vertices retain their degree, and in the pendant-path construction every vertex in $S$ becomes a branching vertex. Counting gives the assertions.
\end{proof}

The parity-template hypothesis is essential. For example, the uniformly prime graph obtained from $K_4$ by attaching one leaf at each of two distinct vertices has only two new vertices, whereas $2b(K_4)-4=4$; the ordinary extension is verified by testing all $30$ starting residues and the $6!$ bijections in \texttt{verify\_audit\_repairs.py}.

\begin{theorem}[Exact augmentation formula]\label{thm:dyadic-exact}
If $G$ is connected of order $n$ and minimum degree at least three, then
\[
\mu_{\rm par}(G)=2s_2(G)-n,
\]
with the right-hand side interpreted as infinity when $s_2(G)=\infty$.
\end{theorem}
\begin{proof}
The infinite case follows from Theorem~\ref{thm:dyadic-span}. For a finite extension of order $N$, choose a parity with $m=\lfloor N/2\rfloor$ odd labels. Every original vertex must receive an odd label by Lemma~\ref{lem:parity-difference}. Writing the odd labels as $b+2i$, $0\le i<m$, replace each original label $f(v)$ by $(f(v)-b)/2$. This is injective, and every original edge difference, previously an even power of two, becomes a power of two after division by two. Thus $s_2(G)\le m$ and $N\ge2s_2(G)$. The upper bound in Theorem~\ref{thm:dyadic-span} is equal to this lower bound after subtracting $n$.
\end{proof}
\begin{corollary}
For a connected dyadically orderable graph of minimum degree at least three, $\mu_{\rm par}(G)=n$. In particular, $\mu_{\rm par}(\operatorname{Cube}_d)=2^d$ for $d\ge3$.
\end{corollary}
\begin{proof}
A dyadic ordering has span $n$, which is minimal by injectivity. Hypercubes have such orderings by binary representation.
\end{proof}

\begin{definition}[Degree-two shortcuts and constrained dyadic span]\label{def:shortcut-span}
Let $G$ be a connected graph of minimum degree at least two. For an independent set $I$ of degree-two vertices, let $R_I$ consist of the unordered pairs of neighbors of vertices of $I$. Call $I$ admissible if these pairs are distinct. Let $G_I$ be the graph obtained by deleting $I$ and adding the edges in $R_I$ that are not already present. Define $s_{2,1}(G_I,R_I)$ to be the minimum span of a dyadic embedding of $G_I$ in which each edge of $R_I$ has difference one, with value infinity if none exists. Put
\[
 \xi(G)=\min_{I\text{ admissible}}s_{2,1}(G_I,R_I).
\]
The empty set is admissible and has constrained span $s_2(G)$.
\end{definition}

\begin{theorem}[Exact parity augmentation at minimum degree two]\label{thm:shortcut-exact}
For every connected graph $G$ of order $n$ and minimum degree at least two,
\[
 \boxed{\mu_{\rm par}(G)=2\xi(G)-n.}
\]
As usual, both sides are interpreted as infinity if there is no suitable embedding. In particular, every such graph with a finite parity extension admits an optimal parity host of even order, and no host of odd order is optimal.
\end{theorem}
\begin{proof}
Suppose $H$ is a connected induced parity-template extension of $G$ of order $N$. Use a starting parity for which the interval has $M=\lfloor N/2\rfloor$ odd labels. Let $I$ consist of the original vertices receiving even labels. By Lemma~\ref{lem:parity-difference}, each of them has degree at most two in $H$, and all its neighbors have odd labels. Since the original degrees are at least two, each such vertex has degree exactly two, both neighbors belong to $G-I$, and its even label must lie between their two consecutive odd labels. Thus $I$ is independent and each of its vertices has two neighbors in $G-I$. Compress the odd labels to the indices $0,\ldots,M-1$. The edges within $G-I$ have dyadic differences after division by two, and the two neighbors of a vertex of $I$ have consecutive compressed labels. No two vertices of $I$ can use the same neighbor pair: their labels would then equal the unique even label between those neighbors. So $I$ is admissible and this compressed injection is valid for $G_I$ with the unit restrictions. In particular, $\xi(G)\le M$ and $N\ge2\xi(G)$.

Conversely suppose $\xi(G)=M<\infty$. Choose an admissible set $I$ and a constrained embedding of its remaining vertices in $[0,M-1]$. For a positive odd start $a$, assign each original vertex $v\notin I$ the label $a+2f(v)$, where $f$ denotes the compressed embedding. For each $w\in I$, its two neighbors are labeled $a+2i$ and $a+2i+2$ for some $0\le i<M-1$; assign $w$ the label $a+2i+1$. Admissibility ensures these intermediate labels are distinct. Retain precisely the edges of $G$ on the original vertices. If some odd positions are missing, fill them one at a time, adding a new vertex with a consecutive-index edge to an already occupied odd position. This is possible because the path on the $M$ odd indices is connected and at least one index is occupied. Each added edge meets a new vertex, and its label difference is two. Finally fill every unoccupied even position $a+2i+1$ by a new leaf at the odd vertex with label $a+2i$. In particular the final even position is available, since no original degree-two vertex can use it. The resulting graph is fixed independently of $a$, is connected, contains $G$ induced, and has $2M$ vertices. All its edges are consecutive or have odd endpoints at dyadic distance.

To get a template for even starts, reverse the offsets of this odd-start template: replace every offset $j$ by $2M-1-j$. The absolute differences are unchanged, and since $2M$ is even, the actual label parity of each vertex is the same under the reversed template at an even start as under the original template at an odd start. Consequently all edges are coprime for both starting parities. This gives a host of order $2M$, completing the proof. If $N$ were an odd optimum, $M=\lfloor N/2\rfloor$ from its template would instead produce a host of even order at most $N-1$, a contradiction.
\end{proof}

Theorem~\ref{thm:dyadic-exact} is the special case in which minimum degree at least three forces $I=\varnothing$. At minimum degree two the unit constraints, rather than an ordinary dyadic embedding alone, determine the exact saving from original even-labeled vertices.

\begin{corollary}[Shortcut-forest obstruction]\label{cor:shortcut-linear-forest}
For a connected graph $G$ of minimum degree at least two, let $\ell_2(G)$ be the largest size of an admissible independent set $I$ of degree-two vertices for which the graph of shortcut edges $R_I$ on $V(G)\setminus I$ is a linear forest. Then
\[
 \mu_{\rm par}(G)\ge n-2\ell_2(G).
\]
If $G$ is obtained from a graph $F$ of minimum degree at least three by subdividing each edge of a set $S\subseteq E(F)$ once, write $h=|V(F)|$, $s=|S|$, and let $\ell(S)$ be the maximum number of edges of a linear forest contained in the graph $(V(F),S)$. Then the bound is
\[
 \mu_{\rm par}(G)\ge h+s-2\ell(S).
\]
In particular, if every edge of $F$ is subdivided once, then
\[
 \mu_{\rm par}(G)\ge |E(F)|-|V(F)|+2.
\]
\end{corollary}
\begin{proof}
Any graph realized by unit-difference edges on distinct integer labels is a subgraph of an integer path, hence a linear forest. A finite constrained span for $I$ is therefore at least $n-|I|\ge n-\ell_2(G)$. Apply Theorem~\ref{thm:shortcut-exact}. In the once-subdivided graph the only degree-two vertices are the new vertices of the edges of $S$, and their shortcut edges are the corresponding edges of $F$. Thus $\ell_2(G)=\ell(S)$. If $S=E(F)$, every linear forest on $h$ vertices has at most $h-1$ edges, giving the last inequality. The assertions also hold when the parity extension cost is infinite.
\end{proof}

\begin{corollary}[Exact costs along a dyadically ordered spanning path]\label{cor:shortcut-hamilton-path}
Let $F$ be connected of order $h$ and minimum degree at least three. Suppose $F$ has a dyadic ordering in which all consecutive labels are joined by edges. Subdivide any $s$ of these consecutive-label edges once, obtaining $G$. Then
\[
 \mu_{\rm par}(G)=h-s.
\]
In particular, subdividing all $h-1$ edges of the spanning path gives parity extension cost exactly one, for example when $F$ is the dyadic distance graph induced on $[0,h-1]$ for any $h\ge5$.
\end{corollary}
\begin{proof}
All $h$ vertices of $F$ must receive odd labels, so the host has at least $2h$ vertices. Take the set of $s$ new degree-two vertices for $I$. Its shortcut pairs are distinct; adding them back gives $G_I=F$, and the assumed dyadic ordering has difference one on all these pairs. Hence $\xi(G)\le h$. Theorem~\ref{thm:shortcut-exact} yields a host of order $2h$ and the exact difference $2h-(h+s)$. Finally, the dyadic distance graph on $[0,h-1]$ contains every consecutive edge and has minimum degree at least three for $h\ge5$: an interior vertex has its two consecutive neighbors and at least one neighbor of distance two, while each endpoint has neighbors of distances one, two and four. This proves the stated infinite example.
\end{proof}

These results concern parity-dependent templates, not arbitrary pairs of templates or unrestricted uniform primality. In particular, the chromatic obstruction does not contradict universal induced embeddings into uniformly prime graphs.

\section{Cartesian products and quantitative induced extensions}\label{nav:sec:products}\label{sec:products}

\subsection{Exact pendant-path counts for Cartesian products}

There is a basic obstruction to preservation under Cartesian products. If $F,H$ are connected and each has at least two vertices, then $F\square H$ is connected and has minimum degree at least two, since
\[
 \deg_{F\square H}(v,h)=\deg_F(v)+\deg_H(h).
\]
It is therefore not uniformly prime, by Theorem~\ref{uni:thm:degree}. The appropriate preservation problem for nontrivial connected Cartesian products is to determine the number $\eta$ of pendant paths needed to obtain uniform primality. If both factors are bipartite, then the product is bipartite, and Theorem~\ref{thm:pendant-exact-deficit} immediately gives $\eta(F\square H)=1$. Theorem~\ref{thm:linear-degenerate-bipartite-paths} also supplies a linear sufficient length at any prescribed vertex when the degeneracy of the product is bounded.

For a nonempty graph $F$, let $\operatorname{Ind}(F)$ be its \emph{independence graph}: the vertices are the maximum independent sets of $F$, and two vertices are adjacent if their sets are disjoint. This graph is classical. Vizing's inequality
\[
 \alpha(F\square H)\le
 \min\{\alpha(F)|V(H)|,\alpha(H)|V(F)|\}
\]
and the characterization of equality by homomorphisms to the independence graph of a factor are discussed by Bre\v{s}ar and Zmazek~\cite[Theorem~1]{BresarZmazek2003}, who credit the latter characterization to Hell, Yu and Zhou~\cite{HellYuZhou1994}. We refine the equality criterion by marking a vertex with exactly one neighbor in the maximum independent set of the product. This extra information is what determines the exact pendant-path count.

\begin{theorem}[A marked independence-graph criterion for Cartesian products]\label{thm:cartesian-marked-independence}
Let $F,H$ be connected graphs of orders $f,h\ge2$, and put $a=\alpha(F)$. Suppose there exists a homomorphism $\varphi:H\to\operatorname{Ind}(F)$. Then $\alpha(F\square H)=ah$. Moreover, some maximum independent set of $F\square H$ has an outside vertex with exactly one neighbor in it if and only if there exist such a homomorphism $\varphi$, a vertex $x\in V(H)$, and a vertex $v\in V(F)\setminus\varphi(x)$ with
\begin{equation}\label{eq:cartesian-marked-condition}
 |N_F(v)\cap\varphi(x)|=1,\qquad
 v\notin\varphi(y)\quad\text{for all }y\in N_H(x).
\end{equation}
Consequently, writing $D=fh-2ah$, the exact pendant-path count is
\[
 \eta(F\square H)=
 \begin{cases}
 1,&D\le0,\\
 D,&D>0\text{ and \eqref{eq:cartesian-marked-condition} holds},\\
 D+1,&D>0\text{ and \eqref{eq:cartesian-marked-condition} fails}.
 \end{cases}
\]
In particular, if $\alpha(F)/f=\alpha(H)/h$ under the homomorphism hypothesis, then \eqref{eq:cartesian-marked-condition} fails, and $\eta(F\square H)=\max\{1,D+1\}$.
\end{theorem}
\begin{proof}
We include the classical fiber argument to make the marking condition explicit. Every independent set in the Cartesian product meets each $F$-fiber in at most $a$ vertices. A homomorphism $\varphi$ supplies an independent set
\[
 I_\varphi=\{(v,x):x\in V(H),\ v\in\varphi(x)\}
\]
of size $ah$: independent sets in each fiber have size $a$, and neighboring fibers are disjoint as subsets of $V(F)$. Thus equality holds in the corresponding fiber bound. Conversely every independent set of size $ah$ meets each $F$-fiber in a maximum independent set, and these sets define such a homomorphism, since edges between neighboring fibers join equal first coordinates.

For $(v,x)\notin I_\varphi$, its number of neighbors in $I_\varphi$ is exactly
\[
 |N_F(v)\cap\varphi(x)|+
 |\{y\in N_H(x):v\in\varphi(y)\}|.
\]
The first summand is at least one because $\varphi(x)$ is a maximum, hence maximal, independent set of $F$. The sum equals one precisely under \eqref{eq:cartesian-marked-condition}. If the two independence ratios are equal, every maximum independent set in the product also meets each $H$-fiber in a maximum independent set; any outside vertex consequently has at least one neighbor in its independent set in each of the two distinct coordinate directions. Its number of neighbors is at least two. Finally the product is not uniformly prime by the minimum-degree obstruction above. The exact formula follows by applying Theorem~\ref{thm:pendant-exact-deficit}.
\end{proof}

\begin{theorem}[Exact augmentation for products of paths and cycles]\label{thm:cartesian-path-cycle-eta}
Let $G=G_1\square\cdots\square G_k$, $k\ge2$, where each $G_i$ is either a path of order at least two or a cycle of order at least three. Let $N=\prod_i|V(G_i)|$. If all cycle factors have even length, then $\eta(G)=1$. Otherwise let $m$ be the smallest odd cycle length among the factors, and let $t$ be its multiplicity. Then
\[
 \alpha(G)=\frac{m-1}{2m}N,
 \qquad
 \boxed{\displaystyle \eta(G)=\frac{N}{m}+\mathbf 1_{\{t\ge2\}}.}
\]
These are exact counts with distinct attachment roots and with independently sufficiently large odd pendant lengths.
\end{theorem}
\begin{proof}
The case with no odd cycles follows from bipartiteness, as discussed above. In the remaining case write $m=2a+1$ and select one factor $F=C_m$, with the product of all other factors denoted by $H$. Use residues modulo $m$ for the vertices of $F$. Its maximum independent sets are precisely
\[
 I_j=\{j,j+2,\ldots,j+2(a-1)\}\pmod m,\qquad j\in\mathbb Z_m.
\]
Indeed the cyclic distances between successive selected vertices are at least two and sum to $2a+1$; exactly one is three and all others are two. This determines the sets above, also when $a=1$. The complement of $I_j$ contains a single edge, with endpoints $j-2,j-1$. Hence the only maximum independent sets disjoint from $I_j$ are $I_{j-1}$ and $I_{j+1}$, so $\operatorname{Ind}(C_m)$ is a copy of $C_m$. The two gap vertices $j-2,j-1$ each have exactly one neighbor in $I_j$, and $I_{j+1}$ omits $j-1$.

Every remaining factor admits a homomorphism to $C_m$. For a path or even cycle use the alternating map to residues $0,1$. For an odd cycle of length $n\ge m$, write $n=m+2b$ and use a closed walk of length $n$ in $C_m$, going once around the cycle and inserting $b$ two-step retracings; a closed walk defines the required homomorphism from $C_n$. The sum modulo $m$ of the factor maps is a map $\psi:H\to C_m$: changing one coordinate along an edge changes exactly one summand by $1$ or $-1$ modulo $m$. Thus $x\mapsto I_{\psi(x)}$ is a homomorphism from $H$ to $\operatorname{Ind}(F)$. Theorem~\ref{thm:cartesian-marked-independence} gives $\alpha(G)=aN/m$, and the independence deficit is $D=N/m$. This general fiber calculation includes the known independence formula for the product of two odd cycles (Hagauer and Klav\v{z}ar~\cite{HagauerKlavzar1996}).

If $t\ge2$, then every maximum independent set meets every fiber in each of two distinct shortest-odd-cycle directions in exactly $a$ vertices, since the upper fiber bound is attained in both directions. Each outside vertex has at least one neighbor in the maximum independent set in each direction. Thus the one-neighbor criterion fails and $\eta(G)=D+1$.

Suppose instead that $t=1$. We may choose every map of a factor of $H$ to $C_m$ so that some vertex maps to zero and all of its neighbors map to one. This is immediate for paths and even cycles by the alternating map. If an odd cycle has length $n=m+2b>m$, then $b\ge1$; begin a closed walk at zero, take the edge to one, traverse the $m$-cycle once starting and ending at one, take $b-1$ excursions from one to zero and back, and finally return from one to zero. Its length is $m+2b$ and both neighbors of the starting vertex of the domain cycle map to one. Take $x$ to be the tuple of these distinguished domain vertices. In the summed map $\psi$ we have $\psi(x)=0$ and $\psi(y)=1$ at every neighbor $y$ of $x$. Consequently the marked vertex $v=m-1$ lies outside $I_0$, has exactly one neighbor in $I_0$, and is omitted by $I_1$. This verifies \eqref{eq:cartesian-marked-condition}, giving $\eta(G)=D$. The final assertion on distinct roots and lengths is part of Theorem~\ref{thm:pendant-exact-deficit}.
\end{proof}

Thus a cylinder $C_m\square P_n$ with odd $m$ and $n\ge2$ requires exactly $n$ pendant paths, whereas an odd square torus $C_m\square C_m$ requires $m+1$. The count for $C_m\square C_n$ with distinct odd $m<n$ is exactly $n$. These are statements about the number of paths, not the minimum number of appended vertices.

\begin{theorem}[Products of balanced complete multipartite graphs]\label{thm:cartesian-multipartite-eta}
For $k\ge2$, let $G=\mathop{\square}_{i=1}^k K_{b_i,\ldots,b_i}$, where factor $i$ has $q_i\ge2$ equal parts of size $b_i\ge1$. Put $N=\prod_i q_i b_i$, $q=\max_i q_i$. Then $\alpha(G)=N/q$. If $q=2$, then $\eta(G)=1$. For $q\ge3$,
\[
 \eta(G)=N-\frac{2N}{q}+
 \begin{cases}
 0,&\text{there is a unique index }i\text{ with }q_i=q
         \text{ and }b_i=1,\\
 1,&\text{otherwise}.
 \end{cases}
\]
In particular a Hamming graph $K_q^{\square k}$ with $q\ge3$ has $\eta=q^{k-1}(q-2)+1$.
\end{theorem}
\begin{proof}
In each factor give the parts distinct residue indices $0,\ldots,q_i-1$. The tuples whose part indices sum to zero modulo $q$ form an independent set: on an edge just one index changes to a different one, with nonzero difference of magnitude less than $q$. In every fiber of a factor having $q_i=q$, precisely one part occurs in this set. Thus its size is $N/q$, matching the upper bound from that factor's fibers.

If two factors attain $q$, then every maximum independent set saturates the fiber bound in both directions, forcing at least two neighbors in it at every outside vertex. If a factor attaining $q$ has $b_i\ge2$, then in each of its fibers a maximum independent set of the product contains one entire part. Any outside vertex is adjacent to all $b_i$ vertices of that part. In either case the one-neighbor criterion fails. Suppose there is a unique largest factor with $b_i=1$. For the maximum independent set defined by sum zero, choose an outside vertex whose index in this factor is one and whose other indices are zero. It has exactly one neighbor in the largest factor's direction (change one to zero). In another direction a single-index change cannot give sum zero: it would have to be $q-1$, unavailable since $q_j<q$. Hence the one-neighbor criterion holds. Apply Theorem~\ref{thm:pendant-exact-deficit} and the minimum-degree obstruction. For $q=2$ the product is bipartite and the count is one.
\end{proof}

\begin{corollary}[Normal Cayley graph powers and the independence-ratio limit]\label{cor:cartesian-cayley-eta}
Let $F$ be a connected Cayley graph of a finite group $\Gamma$ of order $n\ge2$, with an inverse-closed generating set not containing the identity and invariant under conjugation. For $k\ge2$, put $G=F^{\square k}$ and $a=\alpha(F)$. Then
\[
 \alpha(G)=an^{k-1},\qquad
 \eta(G)=\max\{1,n^{k-1}(n-2a)+1\}.
\]
In particular the formula holds for every connected Cayley graph on a finite abelian group.

More generally, for any connected graph $F$ of order $n\ge2$, define
\[
 i_\infty(F)=\lim_{k\to\infty}\frac{\alpha(F^{\square k})}{n^k}.
\]
This is the ultimate independence ratio studied by Hell, Yu and Zhou~\cite{HellYuZhou1994}. Then
\[
 \lim_{k\to\infty}\frac{\eta(F^{\square k})}{n^k}
   =\max\{0,1-2i_\infty(F)\}.
\]
\end{corollary}
\begin{proof}
For the normal Cayley graph, the multiplication map $(g_1,\ldots,g_k)\mapsto g_1\cdots g_k$ is a graph homomorphism to $F$. Indeed, if a coordinate is right-multiplied by a generator, the total product is right-multiplied by a conjugate of that generator, which remains in the generating set. Every target element has exactly $n^{k-1}$ preimages. The inverse image of a maximum independent set of $F$ therefore has size $an^{k-1}$ and is independent; this matches the upper fiber bound for every factor. For $k\ge2$ every outside vertex of any maximum independent set has at least one neighbor in that set in each of the $k$ coordinate directions, so the one-neighbor criterion fails. The first formula for $\eta$ now follows from Theorem~\ref{thm:pendant-exact-deficit}.

For arbitrary connected $F$, the normalized independence ratios decrease by the fiber upper bound, and hence have a limit. For $k\ge2$ the graph $F^{\square k}$ is connected of minimum degree at least two. Its $\eta$ differs by at most one from $\max\{0,n^k-2\alpha(F^{\square k})\}$, by Theorem~\ref{thm:pendant-exact-deficit}. Divide by $n^k$ and pass to the limit.
\end{proof}

The exact augmentation results refine the known independence-number results for Cartesian products and do not claim novelty for those independence ratios themselves. The uniform-primality obstruction pertains to all nontrivial connected products; the remainder of this section develops smaller-template hosts for products admitting dyadic orderings.

\subsection{Dyadic product constructions}

\begin{theorem}[Cartesian products]\label{thm:dyadic-product}
Let $G_1,\ldots,G_d$ be nonempty dyadically orderable graphs of orders $n_1,\ldots,n_d$. If at most one factor order is not a power of two, their Cartesian product is dyadically orderable. Attaching a pendant path of length $2^h-1$ to every vertex of the product, for any $h\ge1$, yields a uniformly prime graph with template complexity at most two.
\end{theorem}
\begin{proof}
Reorder the factors so that $n_1,\ldots,n_{d-1}$ are powers of two. For dyadic orderings $\lambda_i$, the mixed-radix map
\[
\lambda(v_1,\ldots,v_d)=\sum_{i=1}^d\lambda_i(v_i)\prod_{j<i}n_j
\]
is a bijection onto the consecutive offsets from zero to $\prod_i n_i-1$. An edge changing coordinate $i$ has difference $|\lambda_i(v_i)-\lambda_i(w_i)|\prod_{j<i}n_j$, a power of two. The block labeling in the proof of Theorem~\ref{uni:thm:template-two} applies, whether or not the product contains a cycle.
\end{proof}
In particular, the theorem applies to hypercubes, ladders (cf. Corollary~\ref{cat:cor:cycles-ladders}), and rectangular grids with at most one dimension not a power of two.

\begin{lemma}[Unique dyadic matching across an interval cut]\label{lem:dyadic-cut-matching}
The bipartite graph of dyadic-distance edges across any cut of a finite integer interval is a forest. In particular, between two adjacent integer intervals of equal length $m$ there is a unique perfect matching. If the left interval is $[0,m-1]$ and the right interval is $[m,2m-1]$, write its edges as $i\sim m+q_m(i)$. Let $P$ be the least power of two at least $m$, and $k=2m-P$. Then
\begin{equation}\label{eq:dyadic-column-permutation}
 q_m(i)=
 \begin{cases}
 i+P-m,&0\le i<k,\\
 q_{P-m}(i-k),&k\le i<m .
 \end{cases}
\end{equation}
The second branch is empty when $m$ is a power of two.
\end{lemma}
\begin{proof}
Write the cut as the separation between $c$ and $c+1$. Suppose $Q\ge2$ is the largest power-of-two edge length present across it. Every shorter edge crosses within $[c-Q/2+1,c+Q/2]$, an interval of length $Q$. An edge of length $Q$ cannot have both endpoints in this interval. An endpoint outside it has no incident shorter crossing edge and at most one crossing edge of length $Q$. Thus any longest edge has a degree-one endpoint and cannot belong to a cycle. Repeating after deleting the longest edges proves acyclicity, since edges of length one alone are a matching. A forest has at most one perfect matching: the symmetric difference of two perfect matchings would contain a cycle.

For the adjacent equal intervals, take all the length-$P$ edges $i\sim i+P$ for $0\le i<k$. The remaining intervals are $[k,m-1]$ and $[m,P-1]$, adjacent and of equal length $P-m<m$ (empty if $P=m$). Induction gives a matching on them, proving existence, uniqueness, and~\eqref{eq:dyadic-column-permutation}. Consequently, if $m=Rd$ with $R$ a power of two, then
\begin{equation}\label{eq:dyadic-column-scale}
 q_m(Ri+r)=Rq_d(i)+r\qquad(0\le i<d,\ 0\le r<R).
\end{equation}
Indeed this formula gives a perfect matching using scaled dyadic differences, so uniqueness proves it.
\end{proof}

\begin{definition}
For $F$ of order $m$, a column-block dyadic ordering of $F\square P_n$ is a dyadic ordering in which the labels of each copy of $F$ form a consecutive interval of length $m$, not necessarily in the order of the path factors.
\end{definition}

\begin{theorem}[Exact column-block criterion]\label{thm:dyadic-column-orbits}
Let $D_m$ be the restriction of $\mathcal D$ to $[0,m-1]$, and for $n\ge1$ let
\[
 J_{m,n}=\bigcap_{j=0}^{n-1}q_m^{-j}(D_m),
\]
where the inverse image is taken on the edge set of the graph with vertex set $[0,m-1]$. Then $F\square P_n$ has a column-block dyadic ordering if and only if $F$ is isomorphic to a spanning subgraph of $J_{m,n}$. In particular, such an ordering exists for every $n$ if and only if $F$ is a spanning subgraph, up to isomorphism, of $J_{m,\infty}=\bigcap_{j\ge0}q_m^{-j}(D_m)$. The decreasing intersection stabilizes by $n=|E(D_m)|+1$.
\end{theorem}
\begin{proof}
First suppose that the column intervals occur in path order. The matching edges of the Cartesian product between successive columns force their relative label permutations to be $q_m$, by Lemma~\ref{lem:dyadic-cut-matching}. If the first column is labeled by a bijection $p:V(F)\to[0,m-1]$, the labels in column $j$ ($0\le j<n$) must be
\begin{equation}\label{eq:dyadic-column-order}
 mj+q_m^j(p(v)),\qquad v\in V(F).
\end{equation}
Thus all within-column edges are dyadic exactly when $p(F)$ is a subgraph of $J_{m,n}$. Conversely,~\eqref{eq:dyadic-column-order} gives the desired ordering whenever this condition holds.

We show that for $m$ not a power of two, any column-block ordering is necessarily in path order or its reversal. Otherwise two adjacent path columns would occupy blocks separated by $h\ge2$ block positions. A dyadic perfect matching between the blocks $[0,m-1]$ and $[hm,(h+1)m-1]$ would have mean difference $hm$. Its positive differences belong to $[(h-1)m+1,(h+1)m-1]$. If $h\ge3$, this interval contains at most one power of two; a matching would therefore require $hm$ itself to be a power of two, which is impossible. For $h=2$, write $m=R d$, with $R$ a power of two and $d\ge3$ odd. Every crossing difference is greater than $m$, hence is divisible by $R$. A matching must preserve residues modulo $R$, and on each residue class it reduces, after dividing by $R$, to a perfect matching from $[0,d-1]$ to $[2d,3d-1]$. Its mean difference is $2d$, and all differences belong to $[d+1,3d-1]$, which contains at most two powers of two. One power alone is impossible because $2d$ is not a power of two. If two occur, they are consecutive powers $Q,2Q$ with $4\mid Q$. The sum of the $d$ differences would be divisible by four, but it must equal $2d^2\equiv2\pmod4$. This contradiction rules out $h=2$. Hence each successive block index differs by one and the permutation of block indices is monotone. Reversing the path order reduces to the preceding argument. For $m$ a power of two, $q_m$ is the identity, so any column-block ordering implies that $F$ has a dyadic ordering by restriction to one column, and the first argument constructs a path-ordered layout.

Finally, $J_{m,n+1}=D_m\cap q_m^{-1}(J_{m,n})$. Once two successive edge sets are equal all subsequent sets are equal. There can be at most $|E(D_m)|$ strict decreases, proving the claimed stabilization. This also proves the simultaneous all-$n$ criterion, without requiring that different orderings initially use the same first-column labeling.
\end{proof}

\begin{theorem}[Grid and cylinder orders beyond powers of two]\label{thm:dyadic-grid-oddparts}
Put
\[
 \mathcal A=\{d2^a:d\in\{1,3,5\},\ a\ge0\}.
\]
For every $m\in\mathcal A$ and every positive integer $n$, the rectangular grid $P_m\square P_n$ is dyadically orderable. If $m\ge3$, the cylinder $C_m\square P_n$ is dyadically orderable as well. In each case an ordering exists with consecutive path-column blocks.
\end{theorem}
\begin{proof}
By Theorem~\ref{thm:dyadic-column-orbits}, it suffices to construct a spanning path, and for $m\ge3$ a spanning cycle, in $J_{m,\infty}$. For powers of two $q_m$ is the identity; the path of consecutive offsets suffices, and for $m\ge3$ a cycle is obtained by the staircase order consisting of zero, increasing positive odds, and decreasing positive evens. Its edge differences are one or two.

For $d=3$, $q_3=(1,2,0)$ in one-line notation and it rotates the cycle $(0,1,2)$. For $d=5$, $q_5=(3,4,1,2,0)$ and it rotates the cycle $(0,1,3,4,2)$ by two positions. Every edge of these cycles has difference one or two, and the cycles are invariant under $q_d$. Thus $J_{d,\infty}$ contains $C_d$ for $d=3,5$. In particular~\eqref{eq:dyadic-column-order} is an explicit formula on the width-three and width-five cylinders.

For $m=dR$ with $d\in\{3,5\}$ and $R=2^a>1$, use the positions $Ri+r$, $0\le i<d$, $0\le r<R$. By~\eqref{eq:dyadic-column-scale}, the edges of the preceding $d$-cycle at each fixed residue $r$ stay dyadic under every iterate, with all differences multiplied by $R$. Edges at fixed $i$ for which $|r-r'|$ is a power of two also stay dyadic, since all iterates preserve the residue and apply the same permutation to $i$. Therefore $J_{m,\infty}$ contains the spanning Cartesian product $C_d\square D_R$.

To obtain a spanning cycle in it, take the staircase cyclic order of the $R$ residues if $R\ge4$, or the order $0,1$ if $R=2$. In successive residue layers traverse the $d$-cycle with one fixed edge removed, alternating the direction of the resulting path. At each layer boundary the $i$-coordinate agrees, and the residue difference is a power of two. Since $R$ is even the last layer ends at the same $i$-coordinate at which the first began, and the last-to-first residue difference is also a power of two. This gives the required cycle on all $m$ positions, including $R=2$. Deleting a cycle edge gives a spanning path, completing both assertions.
\end{proof}

\begin{theorem}[Exact all-length column-block widths]\label{thm:dyadic-column-complete}
Write $m=2^a d$ with $d$ odd. The following are equivalent:
\begin{enumerate}
\item $P_m\square P_n$ has a column-block dyadic ordering for every $n\ge1$;
\item $J_{m,\infty}$ is connected;
\item $d\in\{1,3,5\}$.
\end{enumerate}
More quantitatively, if $d\notin\{1,3,5\}$, then $J_{m,n}$ is disconnected for every $n\ge4d$. In particular, no connected graph $F$ of order $m$ has a column-block dyadic ordering of $F\square P_n$ in that range.
\end{theorem}
\begin{proof}
For odd $d$, write $q=q_d$ and $P$ for the least power of two at least $d$. First observe that the positive matching displacement
\[
 w(i)=d+q(i)-i
\]
is divisible by four except at $i=d-1$, where $w(d-1)=1$. Indeed, for $d>1$ the first branch of~\eqref{eq:dyadic-column-permutation} has displacement $P\ge4$. In the second branch the displacement equals the corresponding displacement in the smaller odd interval of length $P-d$; the recursion ends at length one, and the unique length-one edge always occurs at the last index. In particular $q(d-1)=0$. It follows that
\[
 q(i)\equiv i-d\pmod4 \quad(i\ne d-1),
 \qquad q(d-1)\equiv(d-1)-d+1\pmod4.
\]
Let $O$ be the cycle of $q$ containing $d-1$, of length $\ell$. Summing the increments on a permutation cycle shows $d\ell\equiv1\pmod4$ for $O$, so $\ell$ is odd. Every other permutation cycle has length divisible by four.

Suppose first that $q$ is not transitive. If $x\in O$ and $y\notin O$ were adjacent in $J_{d,n}$ for $n\ge4\ell$, choose $0\le t<\ell$ with $q^t(x)=d-1$. At the four times $t,t+\ell,t+2\ell,t+3\ell$, the first endpoint is $d-1$, and the other endpoints have distinct residues modulo four, since $q$ on every other cycle adds $-d$ modulo four and $d\ell$ is odd. Two of the other endpoints are therefore distinct odd labels. An odd label adjacent in $D_d$ to the even endpoint $d-1$ must differ by one, since one is the only odd power of two. There is only one such label, namely $d-2$. This is a contradiction. Thus $O$ is disconnected from its nonempty complement in $J_{d,n}$ whenever $n\ge4\ell$, and in particular in $J_{d,\infty}$.

Now suppose $q$ is transitive and $d\ge3$. The graph $J_{d,\infty}$ is invariant under $q$. Every nonempty orbit of undirected edges under $q$ has precisely two neighbors at each vertex: the orbit is of the form $\{\{q^i(v),q^{i+h}(v)\}:0\le i<d\}$ with $1\le h<d$, and $h$ and $-h$ are distinct modulo the odd integer $d$. At vertex $d-1$, these two neighbors have opposite parities. To see this, start at $d-1$ and apply the permutation; the first step ends at the even label zero and every later step before returning to $d-1$ reverses parity. The two positions $h,d-h$ have opposite parity. Thus every invariant edge orbit contains the edge $\{d-2,d-1\}$, since the only possible odd neighbor of $d-1$ is $d-2$. Distinct orbits are disjoint, so there is at most one such orbit.

If $J_{d,\infty}$ is connected, it must therefore be a spanning cycle. Furthermore every edge in it has length one or two. In fact orient the initial edge as $(d-1,d-2)$ and apply $q$ repeatedly to both endpoints. Its signed difference is initially one modulo four. It increases by one modulo four at the first step (from the exceptional first endpoint), decreases by one when the second endpoint takes its exceptional step, and is unchanged at all other steps in the period of length $d$. The signed difference is consequently always one or two modulo four. The only possible positive powers of two with signed residues one or two are one and two.

For $d\ge3$, the only spanning cycle on $[0,d-1]$ using differences one and two is the staircase cycle with edges
\[
 \{0,1\},\quad \{d-2,d-1\},\quad
 \{i,i+2\}\ (0\le i\le d-3).
\]
Indeed vertex zero must join both one and two. Working from left to right, after the forced edges up to $\{i-2,i\}$ have been placed, choosing $\{i,i+1\}$ instead of $\{i,i+2\}$ would close a proper initial cycle whenever $i+1<d-1$. This forces each successive length-two edge; the final length-one edge then closes the cycle. The triangle case $d=3$ is immediate.

The image under $q$ of $\{0,1\}$ is the consecutive pair $\{P-d,P-d+1\}$: both indices lie in the first branch, whose length $2d-P$ is positive and even. Since the staircase has only two length-one edges and $P-d>0$ is odd, we must have $P-d=d-2$. Hence $d=2^k+1$ for some $k\ge1$. If $d\ge9$, the recursion has first branch of length two and remaining length $d-2=2^k-1$. On that remaining odd interval the matching permutation is addition of one modulo $d-2$, by~\eqref{eq:dyadic-column-permutation}. In particular $q(d-2)=d-3$ and $q(d-1)=0$. The image of the staircase edge $\{d-2,d-1\}$ has length $d-3=2^k-2$, which is not a power of two for $k\ge3$. This contradiction leaves precisely $d=3,5$ (and the singleton $d=1$ is immediate). When $q$ is transitive, $J_{d,n}=J_{d,\infty}$ for $n\ge d$, since $q^d$ is the identity.

For the scaling to $m=Rd$, $R=2^a$, project a label $Ri+r$ ($0\le r<R$) to $i$. By~\eqref{eq:dyadic-column-scale}, this projection intertwines $q_m$ and $q_d$. Consider an edge of $J_{m,n}$ whose projected endpoints are distinct. If the two residues modulo $R$ agree, divide all its iterated differences by $R$ to see that the projections form an edge of $J_{d,n}$. If the residues differ, then none of its iterated differences is divisible by $R$; being a power of two it is less than $R$. The two distinct quotient indices must therefore be consecutive under each of the relevant iterates, so again the projections form an edge of $J_{d,n}$. Hence disconnectedness of $J_{d,n}$ implies disconnectedness of $J_{m,n}$. We have proved this disconnectedness for $d\notin\{1,3,5\}$ and $n\ge4d$. Conversely, Theorem~\ref{thm:dyadic-grid-oddparts} constructs spanning paths for all three admitted odd parts, including all their dyadic multiples. Together with Theorem~\ref{thm:dyadic-column-orbits}, this proves all equivalences and the finite-width assertion.
\end{proof}

\begin{corollary}[Exact parity augmentation of cylinders]\label{cor:dyadic-cylinder-exact}
If $m\ge3$, $m\in\mathcal A$ and $n\ge2$, then
\[
 s_2(C_m\square P_n)=mn,\qquad
 \mu_{\rm par}(C_m\square P_n)=mn .
\]
Every such cylinder with one positive pendant path of length $2^h-1$, $h\ge1$, attached at each vertex is uniformly prime with template complexity exactly two. The same template-complexity assertion holds for the grids of Theorem~\ref{thm:dyadic-grid-oddparts} with both dimensions at least two.
\end{corollary}
\begin{proof}
The preceding theorem attains the injectivity lower bound on span. The minimum degree of the cylinder is at least three, so Theorem~\ref{thm:dyadic-exact} yields the exact augmentation. For the common pendant paths apply Theorem~\ref{uni:thm:template-two} to the dyadic ordering: the cylinders and the stated grids all contain a cycle.
\end{proof}

\begin{proposition}[An obstruction to contiguous-column orderings]\label{prop:dyadic-mersenne-columns}
For $m=2^a(2^k-1)$ with $a\ge0$ and $k\ge3$, the grid $P_m\square P_n$, $n\ge2$, has no column-block dyadic ordering.
\end{proposition}
\begin{proof}
Set $d=2^k-1$ and $R=2^a$. By~\eqref{eq:dyadic-column-permutation}, $q_d(i)=i+1\bmod d$. For $R=1$, vertex $d-1$ is isolated in $J_{d,2}$: every possible neighbor is $d-1-p$ for a power of two $p$, and after $q_d$ the difference becomes $d-p$. It cannot be a power of two, since the binary expansion of $d$ has at least three ones.

For arbitrary $R$, use~\eqref{eq:dyadic-column-scale}. Suppose an edge in $J_{m,2}$ joined the last block $R(d-1)+s$ ($0\le s<R$) to $Ri+t$ with $0\le i<d-1$, $0\le t<R$. If $s=t$, divide its two differences by $R$ to obtain the impossible edge at $d-1$ in $J_{d,2}$. If $s\ne t$, the original difference is not divisible by $R$ and must be a power of two less than $R$. This requires $i=d-2$. But under $q_m$ the two labels then become $s$ and $R(d-1)+t$, whose difference exceeds $R$ and is not divisible by $R$, again impossible. Hence the last block is disconnected from the rest in $J_{m,2}$. By Theorem~\ref{thm:dyadic-column-orbits}, this excludes a spanning path in every $J_{m,n}$ with $n\ge2$.
\end{proof}

The obstruction is to the block restriction, not to arbitrary dyadic orderability. For instance, $P_7\square P_2$ has a dyadic ordering by Theorem~\ref{thm:dyadic-product}, but no column-block ordering of height seven. We next distinguish the two notions even when neither grid dimension has an admitted odd part.

\begin{theorem}[Dyadic folding of rectangular grids]\label{thm:dyadic-grid-folding}
If $P_m\square P_n$ is dyadically orderable, then so is $P_{Rm}\square P_{Sn}$ for every pair of powers of two $R,S\ge1$.
\end{theorem}
\begin{proof}
Let $f(i,j)$, $0\le i<m$, $0\le j<n$, be a dyadic ordering with labels $0,\ldots,mn-1$. For a block of $R$ rows and $S$ columns use the reflected local coordinates
\[
 a_i(r)=\begin{cases}r&i\text{ even},\\ R-1-r&i\text{ odd},\end{cases}
 \qquad
 b_j(s)=\begin{cases}s&j\text{ even},\\ S-1-s&j\text{ odd}.\end{cases}
\]
Set
\[
 F(Ri+r,Sj+s)=RS f(i,j)+a_i(r)+R b_j(s),
 \quad 0\le r<R,\quad 0\le s<S.
\]
The local terms give each offset in $[0,RS-1]$ once in each block, so $F$ is a bijection onto $[0,RSmn-1]$. An edge within a block has difference one or $R$. An edge crossing a row-block boundary joins $r=R-1$ to $r=0$ in consecutive row blocks; their $a_i$ values agree because the local orientation is reversed, and the $b_j$ values agree as well. The resulting difference is $RS$ times an original dyadic edge difference. For a column-block boundary the same assertion holds by reflection of the $b_j$ coordinate. All edge differences are positive powers of two. The construction also covers $R=1$ or $S=1$, since the corresponding local offset is zero.
\end{proof}

\begin{theorem}[A genuinely non-column-block infinite grid family]\label{thm:dyadic-seven-grids}
For every $a,b\ge0$, the grid $P_{7\cdot2^a}\square P_{7\cdot2^b}$ is dyadically orderable, although it has no column-block dyadic ordering in either coordinate direction.
\end{theorem}
\begin{proof}
Use the following array of labels for $P_7\square P_7$:
\[
\begin{pmatrix}
44&46&48&32&34&42&40\\
43&45&47&31&30&38&36\\
35&37&39&23&22&6&4\\
3&5&7&15&14&10&2\\
1&9&11&13&12&8&0\\
33&17&19&21&20&24&16\\
41&25&27&29&28&26&18
\end{pmatrix}.
\]
The array contains each integer from zero to forty-eight exactly once. Direct subtraction on its $84$ horizontal and vertical edges gives respectively $10,27,9,24,8,6$ occurrences of absolute differences $1,2,4,8,16,32$, with no other differences. Thus the array is a finite explicit dyadic-order certificate, independently checked by these edge conditions. Apply Theorem~\ref{thm:dyadic-grid-folding} with $R=2^a$ and $S=2^b$ to obtain the unrestricted infinite family. On the other hand Proposition~\ref{prop:dyadic-mersenne-columns}, with $k=3$, rules out a column-block ordering in either direction for every member of this family.
\end{proof}

\begin{corollary}[Exact span and two-template augmentations]\label{cor:dyadic-seven-grid-span}
For $m=7\cdot2^a$, $n=7\cdot2^b$ with $a,b\ge0$,
\[
 s_2(P_m\square P_n)=mn,\qquad
 \mu(P_m\square P_n)\le\mu_{\rm par}(P_m\square P_n)\le mn .
\]
For every $h\ge1$, adjoining a pendant path of length $2^h-1$ at each grid vertex yields a uniformly prime graph of template complexity exactly two.
\end{corollary}
\begin{proof}
The ordering attains the span lower bound from injectivity, and the parity-augmentation upper bound follows from Theorem~\ref{thm:dyadic-span}. The common-path construction of Theorem~\ref{uni:thm:template-two} gives at most two templates; at least two are needed because the graph contains a cycle.
\end{proof}

Thus the exact all-length column-block classification is not a classification of unrestricted grids. In particular, the odd-part-seven family cannot be handled by merely enlarging the list of admitted column-block widths.

\begin{corollary}[The four-corner criterion for rectangular grids]\label{cor:grid-four-corner-cost}
For $m,n\ge3$ let $G=P_m\square P_n$, $v=mn$, and $C$ be the set of its four corners. Then
\[
 \mu_{\rm par}(G)=2\min_{I\subseteq C}s_{2,1}(G_I,R_I)-v\ge v-8.
\]
In particular equality with $v-8$ holds if and only if deleting all four corners and inserting their neighbor-pair shortcuts gives a dyadic ordering on the remaining $v-4$ vertices whose four shortcut edges all have difference one. The exact parity augmentation cost of the $3\times3$ grid is five.
\end{corollary}
\begin{proof}
The corners are exactly the degree-two vertices, and every subset of them is independent with distinct shortcut pairs. The exact expression and lower bound follow from Theorem~\ref{thm:shortcut-exact}; equality requires using all four corners and a compressed span of $v-4$.

For the $3\times3$ grid, any three corners have shortcuts forming a path on the four side-middle vertices, while all four shortcuts form a cycle. In a constrained embedding the cycle is impossible, and the path would force the four side-middle vertices to occupy four consecutive integer positions. The central vertex is adjacent to each of those four vertices and must have a different label. Its label would be outside this four-position interval, giving four consecutive positive edge differences, which cannot all be powers of two. Therefore at most two corners can be selected in any finite constrained span, and $\xi(G)\ge7$. To attain seven, delete the top-left and bottom-right corners and use the array of compressed labels
\[
 \begin{pmatrix}
 *&1&0\\
 2&3&4\\
 6&5&*
 \end{pmatrix}.
\]
Every surviving edge has difference one, two or four, the two shortcut pairs are $\{1,2\}$ and $\{4,5\}$, and every compressed label from zero through six occurs once. Hence $\xi(G)=7$, and the cost is $14-9=5$.
\end{proof}

For a Mersenne square of side $2^k-1\ge3$, the four-corner criterion isolates the exact parity-extension problem into sixteen constrained dyadic-span problems. Ordinary dyadic orderability alone does not imply the optimal four-corner bound.

\begin{corollary}[Improved uniform grid augmentation]\label{cor:grid-mu}
For any positive integers $m,n$, write $B(m)=\min\{M\in\mathcal A:M\ge m\}$. Then
\[
 s_2(P_m\square P_n)\le\min\{nB(m),mB(n)\}<\tfrac43mn,
\]
and
\[
 \mu(P_m\square P_n)\le\mu_{\rm par}(P_m\square P_n)
 \le 2\min\{nB(m),mB(n)\}-mn<\tfrac53mn.
\]
\end{corollary}
\begin{proof}
By Theorem~\ref{thm:dyadic-grid-oddparts}, the grid $P_{B(m)}\square P_n$ has a dyadic ordering, and the first $m$ rows induce $P_m\square P_n$. Interchanging the dimensions gives the other span bound; Theorem~\ref{thm:dyadic-span} gives the augmentation bound. For each $2^a$ with $a\ge2$, the successive members $2^a,5\cdot2^{a-2},3\cdot2^{a-1},2^{a+1}$ of $\mathcal A$ in this scale have ratios $5/4,6/5,4/3$. The initial integers one through six that precede or belong to these scales are themselves in $\mathcal A$. Hence $B(m)<4m/3$ for every positive integer $m$: equality is impossible since if $m$ is not a member of $\mathcal A$ it strictly exceeds the preceding member. This proves both strict inequalities.
\end{proof}

The non-column-block family yields a complementary span bound. Put $C_7(t)=\min\{7\cdot2^a:a\ge0,\ 7\cdot2^a\ge t\}$. By restriction of the ordering in Theorem~\ref{thm:dyadic-seven-grids}, every grid also satisfies $s_2(P_m\square P_n)\le C_7(m)C_7(n)$. Hence the minimum of this expression and the two bounds in Corollary~\ref{cor:grid-mu} may be used in the parity-augmentation bound. This is useful near two odd-part-seven dimensions, without changing the universal strict $5mn/3$ estimate.

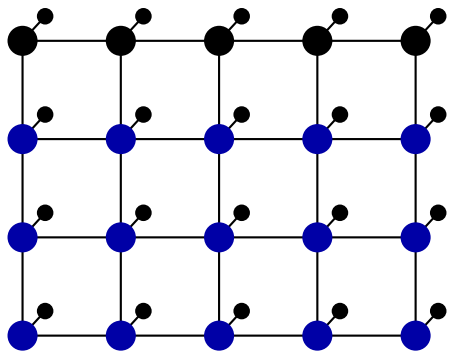
\begin{figure}[ht]
\centering
\begin{tikzpicture}[scale=.65]
\foreach \x in {0,1,2,3,4}{\draw (\x,0)--(\x,3);}
\foreach \y in {0,1,2,3}{\draw (0,\y)--(4,\y);}
\foreach \x in {0,1,2,3,4}{\foreach \y in {0,1,2,3}{\draw (\x,\y)--++(.23,.25) node[circle,fill,inner sep=1.1pt] {};\ifnum\y<3 \node[circle,fill=blue!65!black,inner sep=2pt] at (\x,\y) {};\else \node[circle,fill,inner sep=2pt] at (\x,\y) {};\fi}}
\end{tikzpicture}
\caption[Grid augmentation by a corona]{The $3\times5$ grid (blue vertices) induced in the corona of a $4\times5$ grid. Each core vertex has one pendant neighbor. This illustrates power-of-two padding; the improved construction also permits the corona of the $3\times5$ grid itself.}
\label{fig:grid-augmentation}
\end{figure}
\begin{corollary}[Hypercube augmentation]
If a nonempty connected graph $G$ is an induced subgraph of $\operatorname{Cube}_d$, then $\mu(G)\le2^{d+1}-|V(G)|$.
\end{corollary}
\begin{proof}
The corona of $\operatorname{Cube}_d$ is connected and uniformly prime by the product theorem (for $d=0$ it is a single edge), and contains the prescribed induced subgraph.
\end{proof}
\begin{proposition}[Single-path ladder obstruction]
Let $n\ge3$. Attaching a single positive-length pendant path to a corner of $P_n\square K_2$ cannot yield a graph admitting one fixed offset template for every even start and another for every odd start.
\end{proposition}
\begin{proof}
In a template valid on an entire starting parity, an even actual label can only be adjacent to consecutive labels: any odd prime dividing an edge difference can be made to divide both endpoints by the Chinese remainder theorem, and an even difference between even labels is impossible. In particular, an even label has degree at most two. If the attached path length $t$ is odd, the augmented order is odd, so both extreme labels in an even-starting interval are even and must occupy leaves. The graph has only one leaf, a contradiction. If $t=2k$, exactly $n+k$ labels are even and at most $k$ of them occur on the new path vertices. The ladder has independence number $n$, and its independent sets of size $n$ are precisely its two bipartition classes: one vertex must be selected from each rung, alternating rows. Each class contains a degree-three vertex when $n\ge3$. Thus some degree-three vertex must receive an even label, again a contradiction.
\end{proof}
\begin{figure}[!htbp]
\centering
\begin{tikzpicture}[x=1cm,y=1cm,font=\small,dot/.style={circle,fill=black,inner sep=2pt},core/.style={circle,fill=blue!65!black,inner sep=2.7pt},leaf/.style={circle,fill=black!65,inner sep=1.8pt},term/.style={circle,fill=teal!70!black,inner sep=2.8pt},num/.style={circle,draw,fill=white,inner sep=1.5pt,minimum size=5.5mm},numblue/.style={num,draw=blue!70!black,fill=blue!9},numred/.style={num,draw=red!65!black,fill=red!8},boxnode/.style={rectangle,rounded corners=2pt,draw,fill=white,inner sep=3pt},blue/.style={blue!65!black,semithick},light/.style={black!60},red/.style={red!65!black,semithick}]
\coordinate (q0) at (0.000,0.000);
\coordinate (q1) at (1.200,0.000);
\coordinate (q2) at (0.000,1.200);
\coordinate (q3) at (1.200,1.200);
\coordinate (q4) at (0.650,0.650);
\coordinate (q5) at (1.850,0.650);
\coordinate (q6) at (0.650,1.850);
\coordinate (q7) at (1.850,1.850);
\coordinate (l0) at (-0.297,-0.297);
\coordinate (l1) at (1.320,-0.403);
\coordinate (l2) at (-0.403,1.320);
\coordinate (l3) at (1.560,0.910);
\coordinate (l4) at (0.200,0.650);
\coordinate (l5) at (2.253,0.530);
\coordinate (l6) at (0.530,2.253);
\coordinate (l7) at (2.147,2.147);
\coordinate (a00) at (4.300,0.000);
\coordinate (a01) at (4.300,1.000);
\coordinate (a10) at (5.400,0.000);
\coordinate (a11) at (5.400,1.000);
\coordinate (a20) at (6.500,0.000);
\coordinate (a21) at (6.500,1.000);
\coordinate (pa) at (3.600,0.000);
\coordinate (pb) at (2.950,0.000);
\draw[blue] (q0)--(q1);
\draw[blue] (q0)--(q2);
\draw[blue] (q0)--(q4);
\draw[blue] (q1)--(q3);
\draw[blue] (q1)--(q5);
\draw[blue] (q2)--(q3);
\draw[blue] (q2)--(q6);
\draw[blue] (q3)--(q7);
\draw[blue] (q4)--(q5);
\draw[blue] (q4)--(q6);
\draw[blue] (q5)--(q7);
\draw[blue] (q6)--(q7);
\draw[light] (q0)--(l0);
\draw[light] (q1)--(l1);
\draw[light] (q2)--(l2);
\draw[light] (q3)--(l3);
\draw[light] (q4)--(l4);
\draw[light] (q5)--(l5);
\draw[light] (q6)--(l6);
\draw[light] (q7)--(l7);
\draw[blue] (a01)--(a00);
\draw[blue] (a10)--(a00);
\draw[blue] (a11)--(a01);
\draw[blue] (a11)--(a10);
\draw[blue] (a20)--(a10);
\draw[blue] (a21)--(a11);
\draw[blue] (a21)--(a20);
\draw (a00)--(pa);
\draw (pa)--(pb);
\node[core] at (q0) {};
\node[core] at (q1) {};
\node[core] at (q2) {};
\node[core] at (q3) {};
\node[core] at (q4) {};
\node[core] at (q5) {};
\node[core] at (q6) {};
\node[core] at (q7) {};
\node[leaf] at (l0) {};
\node[leaf] at (l1) {};
\node[leaf] at (l2) {};
\node[leaf] at (l3) {};
\node[leaf] at (l4) {};
\node[leaf] at (l5) {};
\node[leaf] at (l6) {};
\node[leaf] at (l7) {};
\node[core] at (a00) {};
\node[core] at (a01) {};
\node[core] at (a10) {};
\node[core] at (a11) {};
\node[core] at (a20) {};
\node[core] at (a21) {};
\node[leaf] at (pa) {};
\node[leaf] at (pb) {};
\node at (0.925,-0.800) {$Q_3\circ K_1$};
\node at (5.400,-0.650) {ladder with a tail};
\end{tikzpicture}
\caption[Cube corona and ladder with a pendant path]{A cube $Q_3$ with one pendant leaf at every vertex (left), and a ladder $P_3\square K_2$ with a single pendant path at a corner (right). The latter is the shape in the parity-template obstruction.}
\label{fig:cube-ladder}
\end{figure}
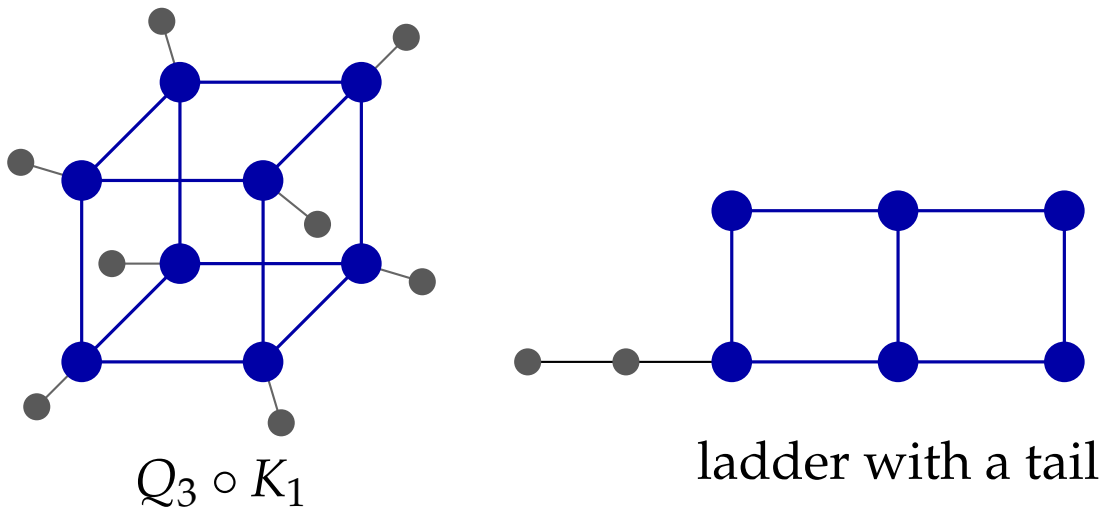

This obstruction concerns parity-dependent templates, not uniform primality itself.

The specialized product and dyadic constructions give linear-order bounds for grid and hypercube families. In particular, Corollary~\ref{cor:grid-mu} bounds grid augmentation by fewer than $5mn/3$ added vertices, and Corollary~\ref{cor:dyadic-cylinder-exact} gives exact parity augmentation for the stated cylinders. Proposition~\ref{prop:dyadic-unrestricted-gap} shows why the converse comparison with unrestricted augmentation cannot hold for all bipartite graphs.

\section{Finite recognition and extremal structure of dyadic embeddings}\label{nav:sec:dyadic-finite}
The equivalence in Theorem~\ref{thm:dyadic-span} reduces parity-template augmentation to embedding in an infinite distance graph. We now establish a uniform finite search bound, classify its complete bipartite subgraphs, and obtain a minimal planar bipartite forbidden subgraph not detected by that classification. Here and below, a dyadic embedding need not preserve nonedges unless this is explicitly required.

\begin{theorem}[Exponential finite span bound]\label{thm:dyadic-finite-span}
Let $G$ be a connected graph of order $n\ge2$. If $s_2(G)<\infty$, then
\[
 s_2(G)\le 2^{n-1},\qquad \mu_{\rm par}(G)\le 2^n-n.
\]
More generally, if $G$ has an induced embedding into $\mathcal D$, it has such an embedding of span at most $1+(4^{n-1}-1)/3$. In the first assertion the embedding may be chosen with every edge of a prescribed spanning tree having length at most $2^{n-2}$; in the induced assertion the corresponding bound is $4^{n-2}$.
\end{theorem}
\begin{proof}
Fix a spanning tree $T$ and an embedding. Translate a root to zero. Each oriented tree edge has a signed power of two as its coordinate increment, and every pairwise coordinate difference is a signed sum along a tree path. Divide all coordinates by the smallest tree-edge length; the resulting coordinates are integers, and the property of being a nonzero signed power of two is preserved for every pair. Thus the smallest tree length is one.

Consider a gap between consecutive distinct tree lengths. Let $S$ be the sum of all tree lengths below the gap, with multiplicity, and let $P$ be the first length above it. If $P>2S$, replace every tree increment of length at least $P$ by that increment multiplied by $P'/P$, retaining its sign, where $P'$ is a power of two with $S<P'\le P$. Assign coordinates anew by summing the increments along root paths. For any pair of vertices, write its old difference as $L+H$, with $|L|\le S$ and $H$ a multiple of $P$. Its new difference is $L+H'$ with $H'=(P'/P)H$, a multiple of $P'$. If $H\ne0$, then $|H'|\ge P'>S$ and the new difference cannot be zero. If $H=0$, the difference is unchanged. Hence injectivity is preserved.

If both $L$ and $H$ are nonzero, the old difference cannot have absolute value a power of two: its 2-adic valuation equals that of $L$ (since $0<|L|<P$), whereas $|L+H|\ge P-|L|>S\ge|L|$. If an old difference is dyadic, therefore one of $L,H$ vanishes, and scaling the high increments preserves its dyadic property. This holds for every graph edge, not just the tree. If inducedness is required, insist also that $P'>2S$; the same argument shows that a difference with both parts nonzero remains nondyadic, while differences with just one nonzero part preserve both dyadic and nondyadic status. The high increments remain integral powers of two.

Process the tree lengths in increasing order, grouping equal lengths and processing gaps from bottom to top. In the noninduced case, whenever $P>2S$, choose the smallest power of two strictly exceeding $S$. It is at most $2S$ and exceeds every lower length. All higher lengths scale together, so no change affects earlier lengths or their order. Write the final lengths, with multiplicity, as $d_1\le\cdots\le d_{n-1}$ and let $S_i=d_1+\cdots+d_i$. We have $d_1=1$ and $d_{i+1}\le2S_i$, either by the compression step, by the absence of a large gap, or because the lengths are equal. Induction gives $d_i\le2^{i-1}$ and $S_i\le2^i-1$: if the latter holds at $i$, then $d_{i+1}<2^{i+1}$ and, being a power of two, is at most $2^i$. The difference between any two coordinates has absolute value at most $S_{n-1}$. This proves the stated span and tree-length bound, followed by the parity-extension bound from Theorem~\ref{thm:dyadic-span}.

In the induced case choose the smallest power $P'>2S$ at a gap with $P>2S$. Suppose $S_i\le(4^i-1)/3$. Then $2S_i<4^i$, so the selected power is at most $4^i$; the lengths requiring no compression, including repeated ones, also satisfy this bound. Starting from $d_1=1$, induction yields $d_i\le4^{i-1}$ and $S_i\le(4^i-1)/3$. The pairwise argument above retains nonadjacency as well as adjacency, proving the induced assertion.
\end{proof}

\begin{corollary}[Finite dyadic recognition]\label{cor:dyadic-recognition}
Whether a connected graph $G$ of order $n$ has $\mu_{\rm par}(G)<\infty$ can be decided deterministically in time $2^{O(n\log n)}$ and polynomial space, and in the finite case the exact value of $s_2(G)$ can be computed within those bounds. The decision problem belongs to $\mathsf{NP}$. The same complexity upper bounds hold for induced embeddability in $\mathcal D$ and for computing the minimum span of an induced embedding.
\end{corollary}
\begin{proof}
The singleton is immediate. Root any spanning tree. Enumerate for its $n-1$ edges all signed lengths $\pm2^j$, $0\le j\le n-2$, and reconstruct coordinates by path sums. Check injectivity and that every graph edge has a dyadic difference. Each candidate uses $O(n^2)$ bits for the coordinates and can be checked in polynomial time; there are $(2(n-1))^{n-1}$ candidates. Theorem~\ref{thm:dyadic-finite-span} guarantees completeness, and Theorem~\ref{thm:dyadic-span} identifies the decision with finiteness of parity augmentation. The list of signed lengths is a polynomial-length witness. To compute the minimum span, retain the smallest span over all successful assignments: every minimum-span embedding has span at most $2^{n-1}$ and hence tree-edge lengths at most $2^{n-2}$. In the induced case enumerate $0\le j\le2(n-2)$ and check nonedges too. The induced span bound implies that a minimum-span induced embedding also has all its tree-edge lengths at most $4^{n-2}$, since $(4^{n-1}-1)/3<2\cdot4^{n-2}$. The same minimization is therefore exact in that case.
\end{proof}

\subsection{Polynomial induced span and common hosts from bridge decompositions}
The induced requirement asks for more than containing a tree or another sparse graph as a subgraph of $\mathcal D$: no nonedge of the core may have a dyadic coordinate difference. The following separation argument gives a polynomial bound for trees of fixed maximum degree and for a wider class assembled along bridges. Related notions in the hypercube literature include induced cubical dimension~\cite{Harary1988Cubical} and bounded-degree tree embeddings of constant dilation and congestion~\cite{BhattChungLeightonRosenberg1992}; here the host is the integer distance graph and every nonedge is preserved.

\begin{lemma}[Separated signed dyadic neighborhoods]\label{lem:dyadic-signed-neighborhoods}
Let $M$ be a positive power of two, and put $t=2M$. For $d\ge1$ let
\[
 b_j=(-1)^j2^jt\quad(0\le j<d),\qquad
 W_j=[b_j-M+1,b_j+M-1]\cap\mathbb Z.
\]
The $W_j$ are mutually disjoint, avoid zero, and no pair of positions from distinct $W_j$ has a dyadic difference. The only position of $W_j$ adjacent to zero in $\mathcal D$ is $b_j$.
\end{lemma}
\begin{proof}
For $i<j$, $|b_j-b_i|/t$ is either $2^j+2^i$ or $2^j-2^i$. In the first case it has two nonzero binary digits. In the second case $j-i$ is even and at least two, so it has at least two nonzero binary digits. In both cases the ratio is an integer at least three and is not a power of two. Its distance, after multiplication by $t$, from every positive power of two is at least $t$: powers at least $t$ are integer multiples of $t$, and smaller powers are less than $t$. Any two neighborhood perturbations change the signed difference by at most $2(M-1)<t$. In particular the neighborhoods cannot meet or have a dyadic pair. Finally $|b_j|\ge t$, and the distance from $|b_j|$ to any other power of two is at least $t/2=M$. A perturbation of absolute value at most $M-1$ therefore gives a dyadic absolute value only at the center itself, and never gives zero.
\end{proof}

\begin{theorem}[Polynomial induced dyadic span of bounded-degree trees]\label{thm:dyadic-induced-tree-poly}
For integers $D\ge2$ and $n\ge1$, every tree of order at most $n$ and maximum degree at most $D$ admits an induced embedding in $\mathcal D$ of span at most
\[
 2^{(D+1)\lfloor\log_2 n\rfloor}\le n^{D+1}.
\]
In particular the induced span of every subcubic tree is at most $n^4$. The construction of the coordinates takes polynomial time in the order of the tree.
\end{theorem}
\begin{proof}
Set $B=2^{D+1}$ and induct on $h=\lfloor\log_2 n\rfloor$. A singleton is embedded at zero. For a tree of order at most $n$, choose a centroid $v$ (a vertex whose deletion leaves components of order at most half the tree order). Such a vertex exists: whenever a component of the deletion of the current vertex has more than half the vertices, move into that component along its incident edge; the heavy component strictly decreases in size if another move is required. Each remaining component has at most $\lfloor n/2\rfloor$ vertices, and there are $d\le D$ components. The case $d=0$ is immediate. By induction each component has an induced embedding of span at most $M=B^{h-1}$. Translate it so that its unique neighbor of $v$ is at zero; all its coordinates now lie in $[-M+1,M-1]$. Put $v$ at zero and translate the $j$th component by $b_j$ of Lemma~\ref{lem:dyadic-signed-neighborhoods}. Its root is the unique vertex joined to zero in the distance graph, and the distinct component images have no unintended dyadic pairs. Inducedness within components is unchanged. Thus the complete embedding is induced.

For $d\ge2$ the distance between the extreme centers is $t(2^{d-1}+2^{d-2})=3\cdot2^{d-1}M$. Adding the possible two endpoint perturbations and one for the span gives at most $(3\cdot2^{D-1}+2)M-1\le BM$. For $d=1$ the span including zero is at most $3M\le BM$. This proves the induction (including smaller trees at the same $h$). Centroids, component lists and translations can be computed recursively in polynomial time; the coordinates have $O(D\log(2n))$ bits and we may use $D\le\max\{2,n-1\}$ in the algorithm.
\end{proof}

\begin{theorem}[Polynomial induced span for bounded pieces joined by bridges]\label{thm:dyadic-bridge-pieces-poly}
Fix $b\ge1$ and $D\ge2$. Let $G$ be connected of order $n$ and maximum degree at most $D$. Delete every bridge, and suppose the resulting components have order at most $b$. Then $G$ is inducedly dyadically embeddable if and only if every such component is inducedly dyadically embeddable. In the affirmative case, put
\[
 S=1+(4^{b-1}-1)/3,\quad L=bD+3+\lceil\log_2 S\rceil.
\]
There exists an induced embedding of span at most $2^{L\lfloor\log_2 n\rfloor}\le n^L$, computable in polynomial time for fixed $b,D$.
\end{theorem}
\begin{proof}
Necessity is by restriction: a component after bridge deletion is induced in $G$. Contracting these components gives a tree, since two different bridge edges forming a cycle after contraction would not be bridges. Give each node weight equal to the order of its component. There is a weighted centroid, by the same heavier-than-half descent argument as for trees. The component $C$ at this node is the central piece, and every remaining component of the contracted tree represents a connected subgraph of order at most $n/2$, joined to $C$ by just one bridge. These subgraphs inherit the same hypotheses. There are $d\le bD$ bridges incident with $C$.

Put $B=2^L$ and induct on $h=\lfloor\log_2 n\rfloor$. For $h=0$ use a singleton. If $C=G$, Theorem~\ref{thm:dyadic-finite-span} gives span at most $S$ (also for singletons), which suffices. Otherwise let $M=B^{h-1}$. Apply the induction to each remaining subgraph, translate its embedding so that its bridge endpoint outside $C$ is at zero, and retain the resulting local coordinates in $[-M+1,M-1]$. Take an induced embedding $c$ of $C$ of span at most $S$, whose existence follows from Theorem~\ref{thm:dyadic-finite-span}. Scale its coordinates by $Q=2^{d+3}M$. For the $j$th bridge with endpoint $u_j\in C$, put the corresponding subgraph at $Qc(u_j)+b_j$ plus its local coordinates, with $b_j$ as in Lemma~\ref{lem:dyadic-signed-neighborhoods}. Thus every vertex off $C$ is represented by a core anchor plus a nonzero local displacement of absolute value at most $R=(2^d+1)M-1$. Local displacement sets of distinct subgraphs are disjoint, even when the corresponding anchors differ; all exclude zero.

For vertices having the same anchor the separation lemma gives precisely their intended bridge adjacency and excludes edges between different subgraphs. For two distinct anchors, the coordinate difference is $H+z$, where $H$ is a nonzero multiple of $Q$ and $|z|\le2R<Q/2$. If $z=0$, both vertices must be in $C$, by the disjointness just noted, and inducedness follows from $c$ and dyadic scaling. If $z\ne0$, $H+z$ is nonzero and has the same $2$-adic valuation as $z$, whereas $|H+z|>|z|$. Consequently its absolute value is not a power of two. This excludes every unintended cross-anchor pair and proves injectivity as well as inducedness. The span is at most $Q(S-1)+2R+1\le QS\le BM$. Induction completes the bound. Recognition and construction within the bounded-size pieces can use the finite enumeration of Corollary~\ref{cor:dyadic-recognition}; all other steps are tree decompositions and translations with polynomial bit complexity.
\end{proof}

\begin{corollary}[A common polynomial-order two-template host]\label{cor:dyadic-common-tree-host}
Fix $D\ge2$. For every $n$ there is a single connected uniformly prime graph of order at most $2n^{D+1}$, admitting at most two templates, that contains every tree of order at most $n$ and degree at most $D$ as an induced subgraph. Likewise for fixed $b,D$, all graphs satisfying the affirmative case of Theorem~\ref{thm:dyadic-bridge-pieces-poly} with order at most $n$ occur as induced subgraphs of a single connected uniformly prime graph of order at most $2n^L$ admitting at most two templates.
\end{corollary}
\begin{proof}
For the tree case put $M=2^{(D+1)\lfloor\log_2 n\rfloor}$, and for the bridge-piece case put $M=2^{L\lfloor\log_2 n\rfloor}$. Let $F$ be the full dyadic distance graph on $[0,M-1]$. Every embedding furnished by the corresponding theorem can be translated into this interval, and is induced in $F$. Take the one-leaf corona of $F$. It is connected, since $F$ includes the consecutive-position path. On any interval of order $2M$ partition the labels into consecutive pairs, assign the odd member of pair $i$ to position $i$ of $F$ and the other member to its leaf. Edges in $F$ join odd labels of dyadic difference, while leaf edges join consecutive labels. The two assignments according to the starting parity are fixed templates. The induced subgraphs on original core positions are unchanged in this corona. The order bound follows from the two choices of $M$.
\end{proof}

For example, the bridge-piece result applies to any bounded-degree graph formed by connecting vertex-disjoint even cycles of bounded length, triangles and singleton vertices by bridges in a tree arrangement. A triangle has the induced dyadic representation $0,1,2$. For an even cycle $C_{2k}$, $k\ge2$, start with the zero vector in $\{0,1\}^k$ and flip coordinates $1,\ldots,k,1,\ldots,k$ successively. The first $2k$ vectors are distinct, and two of them have Hamming distance equal to their shorter cyclic distance, since each segment of at most $k$ flips uses different coordinates. Mapping a vector $x$ to $\sum_{i=0}^{k-1} x_{i+1}4^i$ gives an induced embedding into $\mathcal D$: for a difference involving at least two nonzero signed base-four digits, division by the smallest occurring power of four leaves an odd integer whose absolute value exceeds one, as is seen by dominating all smaller digits by the highest one. Such a difference is not dyadic. This supplies every piece required for the application. The bridge hypothesis is essential to the construction; cycles sharing vertices are not covered merely by this argument. The common-host conclusion is different from a degree-preserving extension for one particular tree and does not claim optimal host order.

\begin{theorem}[Complete bipartite dyadic embeddings]\label{thm:dyadic-biclique-classification}
For $1\le r\le s$, the graph $K_{r,s}$ is dyadically embeddable exactly in the following cases: $r=1$, or $r=2$ and $s\le4$. In particular, $K_{2,5}$ and $K_{3,3}$ are minimal forbidden subgraphs for dyadic embeddability among complete bipartite graphs, and each is minimal under arbitrary proper subgraph deletion.
\end{theorem}
\begin{proof}
Stars embed by distinct powers of two, and $K_{2,4}$ has sides $\{0,3\}$ and $\{-1,1,2,4\}$. Proposition~\ref{prop:dyadic-unrestricted-gap} excludes $K_{2,5}$. It remains to exclude $K_{3,3}$.

We record the pairs of vertices of $\mathcal D$ with at least three common neighbors. Translate the pair to $0,d$ with $d>0$. Exterior common neighbors arise from a representation $d=2^j-2^i$, $j>i$, giving two exterior neighbors. Interior common neighbors arise from $d=2^i+2^j$, giving two neighbors for unequal powers and one for equal powers. Each type has at most one representation (the first by 2-adic valuation, the second by binary expansion). Both a difference and a sum representation are possible only if $d$ is a power of two or $d=3\cdot2^k$: the odd part of a difference of powers is $2^h-1$, which has at most two nonzero binary digits only for $h=1,2$. Thus at least three common neighbors occurs precisely in the following two cases:
\[
\begin{array}{c|c}
 d & \text{full set of common neighbors of }0,d\\\hline
 2^k,\ k\ge1 & \{-d,d/2,2d\}\\
 3u,\ u=2^k,\ k\ge0 & \{-u,u,2u,4u\}.
\end{array}
\]
In particular the second case is exactly the case of four common neighbors.

If the two chosen vertices are in one side of a $K_{3,3}$ and $d$ is a power of two, its opposite side would have to consist of the three displayed common neighbors. Any further vertex adjacent to $-d,2d$ lies in their full common-neighbor set $\{-2d,0,d,3d\}$. The candidates other than $0,d$ differ from $d/2$ by $5d/2$, not a power of two. If $d=3u$, any three of the four displayed common neighbors include one of the pairs $\{-u,u\}$, $\{2u,4u\}$. By reflection about $3u/2$ we may use the first pair. Its full common-neighbor set is $\{-3u,0,3u\}$. The only candidate other than $0,3u$ is $-3u$, whose distances to the other two possible opposite vertices $2u,4u$ are $5u,7u$. Neither is dyadic. This excludes $K_{3,3}$ and hence all $K_{r,s}$ with $r\ge3$.

For minimality, $K_{2,5}$ with one edge removed embeds with first side $0,3$ and second side $-1,1,2,4,-2$, where the missing edge joins $3$ to $-2$. For $K_{3,3}$ with one edge removed use sides $0,3,-3$ and $-1,1,2$, where the missing edge joins $-3$ to $2$. In each graph all edges are equivalent under automorphisms, and every proper subgraph is contained in an edge-deleted graph. The two embeddings therefore prove minimality.
\end{proof}

\begin{theorem}[A planar bipartite minimal obstruction]\label{thm:dyadic-planar-obstruction}
Let $J$ be obtained from $K_{4,4}$ by deleting the four edges of a $K_{2,2}$ on two vertices of each side. Then $J$ is planar and bipartite, contains neither $K_{2,5}$ nor $K_{3,3}$, and is not dyadically embeddable. Every proper subgraph of $J$ is dyadically embeddable; indeed every single-edge deletion is dyadically orderable on eight consecutive positions.
\end{theorem}
\begin{proof}
Write the sides as $a,b,p,q$ and $x,y,z,w$, with all edges incident with $a$ or $b$, together with all edges from $p,q$ to $x,y$. Draw the four paths of length two from $a$ to $b$ via $x,y,z,w$ in cyclic order. In the face between the paths via $x$ and $y$, draw two additional internally disjoint paths of length two from $x$ to $y$ through $p$ and $q$. This gives a planar drawing. Its four vertices of degree four and four of degree two, and the stated adjacencies, exclude $K_{2,5}$ and $K_{3,3}$: any three vertices in either side include a vertex of degree two.

Suppose it has a dyadic embedding. By the four-common-neighbor classification in Theorem~\ref{thm:dyadic-biclique-classification}, translate and reflect so that $a,b$ occupy $0,3u$ for a power of two $u$, and $x,y,z,w$ occupy $-u,u,2u,4u$ in some order. The vertices $x,y$ themselves must have four common neighbors $a,b,p,q$. Among the six pairs in $\{-u,u,2u,4u\}$, only the pairs $\{-u,2u\}$ and $\{u,4u\}$ have difference three times a power of two. They are exchanged by reflection, so take $\{x,y\}=\{-u,2u\}$. Its full common-neighbor set in $\mathcal D$ is $\{-2u,0,u,3u\}$. One of these four positions, namely $u$, is already occupied by $z$ or $w$. It is impossible for four distinct vertices $a,b,p,q$ to use the four common-neighbor positions. This is the required obstruction.

There are two edge orbits under automorphisms: edges joining two degree-four vertices and edges joining a degree-four vertex to a degree-two vertex. This follows from interchanging the sides and permuting the two vertices in each of the four displayed groups. The following explicit embeddings of the respective edge deletions use each of $0,\ldots,7$ once:
\[
\begin{array}{c|rrrr|rrrr}
\text{deleted edge}&a&b&p&q&x&y&z&w\\\hline
 ax&2&4&1&7&5&3&0&6\\
 az&4&2&5&7&3&6&1&0
\end{array}
\]
Directly subtracting labels on each remaining edge gives absolute differences in $\{1,2,4\}$. Every proper subgraph is a subgraph of some single-edge deletion, including vertex deletions since $J$ has no isolated vertices. This proves minimality. In particular, the two complete bipartite obstructions alone are not sufficient even within the class of planar bipartite graphs. For $J$, Theorem~\ref{thm:dyadic-span} gives $\mu_{\rm par}(J)=\infty$, although its unrestricted induced-extension cost is finite by Theorem~\ref{thm:polynomial-extension}.
\end{proof}

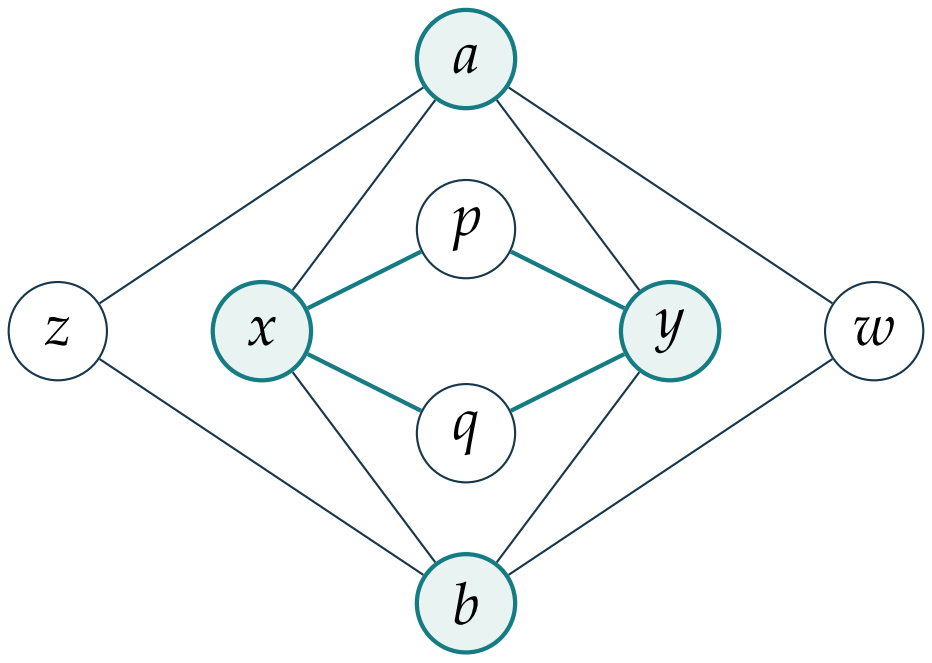
\begin{figure}[!htbp]
\centering
\begin{tikzpicture}[scale=.9,core/.style={circle,draw=CoverTeal,fill=CoverWash,thick,inner sep=2pt,minimum size=6.5mm},peripheral/.style={circle,draw=CoverInk,fill=white,inner sep=2pt,minimum size=6.5mm}]
\node[core] (a) at (0,2) {$a$};
\node[core] (b) at (0,-2) {$b$};
\node[core] (x) at (-1.5,0) {$x$};
\node[core] (y) at (1.5,0) {$y$};
\node[peripheral] (z) at (-3,0) {$z$};
\node[peripheral] (w) at (3,0) {$w$};
\node[peripheral] (p) at (0,.75) {$p$};
\node[peripheral] (q) at (0,-.75) {$q$};
\foreach \v in {x,y,z,w}{\draw[CoverInk] (a)--(\v);\draw[CoverInk] (b)--(\v);}
\foreach \v in {p,q}{\draw[CoverTeal,thick] (x)--(\v);\draw[CoverTeal,thick] (y)--(\v);}
\end{tikzpicture}
\caption[An eight-vertex planar dyadic obstruction]{The graph $J=K_{4,4}-E(K_{2,2})$. The two vertices $a,b$ have the four common neighbors $x,y,z,w$; the two vertices $x,y$ have the four common neighbors $a,b,p,q$. The incompatible common-neighbor configurations exclude every dyadic embedding, although deleting any edge gives a dyadically orderable graph.}
\label{fig:dyadic-planar-obstruction}
\end{figure}

\begin{theorem}[Sharp size bound for arbitrary dyadic embeddings]\label{thm:dyadic-edge-extremal}
Define $\Phi(n)=\sum_{j\ge0}(n-2^j)_+$ for integers $n\ge1$, where $(x)_+=\max(x,0)$. Every dyadically embeddable graph of order $n$ has at most $\Phi(n)$ edges. The bound is attained by the full dyadic distance graph on $n$ consecutive positions. If $n$ is not a power of two, every graph attaining the bound is isomorphic to that graph. More precisely, after translation, reflection and division by a common power of two, every extremal position set consists of $0,\ldots,n-1$, or, when $n\ge4$ is a power of two, $0,\ldots,n-2,n$. Both forms in the latter case attain the bound.
\end{theorem}
\begin{proof}
Let $A$ be a set of $n$ distinct integer positions and count all dyadic pairs in $A$. It suffices to show the assertion for this full distance graph, since any graph embedded on $A$ is its spanning subgraph. Induct on $n$, the singleton being immediate. Translate and divide by the greatest common power of two dividing all pairwise differences if necessary, so that both parities occur, preserving every dyadic pair. Let the parity-class sizes, in increasing order, be $a,b>0$. The two parity classes, after subtraction of their parity and division by two, contribute at most $\Phi(a)+\Phi(b)$ by induction. Opposite parity pairs can be dyadic only at distance one. Their graph consists of disjoint consecutive-position paths, with at most $n-1$ edges and at most $2a$ edges. Hence the total is at most
\[
 \Phi(a)+\Phi(b)+\min(2a,n-1).
\]
Let $q$ be the smallest power of two strictly greater than $a$, so $q/2\le a\le q-1$. In the difference $\Phi(a+b)-\Phi(a)-\Phi(b)$, each summand corresponding to $2^j\le a$ contributes $2^j$, giving a total of $q-1$. Powers strictly between $a$ and $b$ (including $b$) each contribute $a$, and powers strictly between $b$ and $a+b$ each contribute $a+b-2^j$. If $b\ge q$, the $q$ summand contributes $a$, so the difference is at least $q-1+a\ge2a$. If $b<q$, both sizes are at least $q/2$; the only possible extra positive summand is at $q$ and contributes $n-q$. The difference then equals $n-1$. These bounds prove the induction. Consecutive positions attain $\Phi(n)$ by direct counting.

For the equality statement, assume $n$ is not a power of two. If $b<q$, equality requires $\min(2a,n-1)=n-1$. If $b\ge q$, equality requires $a=q-1$ and no positive contribution from powers beyond $q$. In particular $n\le2q$, so $b=q$ or $q+1$. The second possibility gives the excluded power-of-two order $n=2q$; when $b=q$, once again $2a=n-1$. Thus in either case the opposite-parity graph must have all $n-1$ possible consecutive-position edges. The normalized positions must be a single consecutive run. Undoing translation and scaling still gives a distance graph isomorphic to the one on consecutive positions. Equality for the embedded graph also requires retaining all its edges.

For $n$ a power of two, the preceding argument gives a consecutive normalized set unless $n=2q$, $a=q-1$ and $b=q+1$. In this case every minority-parity vertex must have both unit-distance neighbors, and both parity classes must attain their own extremal counts. The majority class, after rescaling by two, has order $q+1$ not a power of two (here $q\ge2$), so by the established equality statement it is an arithmetic progression of power-of-two step. The two neighbors of any minority vertex give a consecutive pair in this rescaled majority class, forcing step one. In the original coordinates the majority labels thus occupy $q+1$ successive positions of their parity, and the minority labels occupy $q-1$ of the $q$ gaps between them. If $q=2$ there is just one minority label. If $q\ge4$, the minority class also has non-power-of-two order, so in its rescaled coordinates it is an arithmetic progression of power-of-two step. A step of at least two would require span at least $2(q-2)+1>q$, impossible within the $q$ available gaps. Hence the minority labels occupy $q-1$ consecutive gaps, leaving one end gap empty. Up to reflection and translation this is exactly the set $\{0,1,\ldots,n-2,n\}$. Conversely, for $n=2^k\ge4$, removing $n-1$ from the consecutive set loses $k$ dyadic pairs and adding $n$ gains $k$, so the second form is extremal as well. This proves the full equality description (the orders one and two are immediate).
\end{proof}

For $n=2^k$, the second normalized form gives the only additional extremal position set apart from the consecutive one. The theorem extends the consecutive-offset count used for the exact two-template extremal problem in Section~\ref{nav:sec:two-template} to arbitrary finite dyadic configurations. The compression theorem provides a finite recognition method. The overlap constructions below show that no finite forbidden family can characterize dyadic embeddability, even among planar bipartite graphs.

\begin{theorem}[Sharp triangle-free dyadic edge scale and stability]\label{thm:dyadic-triangle-free-extrema}
Let $G$ be a triangle-free graph of order $n$ admitting a dyadic embedding with position set $A$. Write $D(A)$ for the full dyadic distance graph on $A$ and $e_A=|E(D(A))|$. Then
\[
 \boxed{\displaystyle |E(G)|\le\frac23 n\log_2 n
 -\frac16\bigl(n\log_2 n-e_A\bigr).}
\]
In particular the maximum size of a triangle-free dyadically embeddable graph is $\frac23 n\log_2 n+O(n)$, with the same asymptotic for connected bipartite graphs.

If a sequence of such graphs has $|E(G)|=(2/3-o(1))n\log_2 n$, then in every dyadic embedding its full host has $(1-o(1))n\log_2 n$ edges and $(1-o(1))n\log_2 n$ triangles. All but $o(n\log n)$ of those triangles contain exactly one edge absent from $G$, and all but $o(n\log n)$ of the absent edges belong to three host triangles.
\end{theorem}
\begin{proof}
Translate $A$ to nonnegative integers. Recursively partition by parity, subtract the parity and divide by two in each child. Stop at singleton or empty sets. This is a finite binary tree of residue classes, since sufficiently many binary digits distinguish all positions. At a node containing $m$ positions write $a\le b$ for the child sizes, $m=a+b$, and $C$ for the number of edges between the children in the node's rescaled coordinates. These are precisely the unit-difference edges. They form a disjoint union of paths, with $C\le2a$. Write $t$ for the number of paths of two successive unit edges, counted by their middle vertices. Each is a triangle in the full host, since its outer endpoints are at distance two. Counting vertices incident with two cross edges separately in the two classes gives
\[
 t\ge(C-a)_++(C-b)_+.
\]
Indeed in each class the sum of cross degrees is $C$, and each degree is at most two. Counting both classes counts distinct middle vertices.

Put $H(x)=-x\log_2x-(1-x)\log_2(1-x)$, with $0\log_2 0=0$. We claim
\[
 3C-t\le\tfrac32 m H(a/m)+\tfrac12 C.\tag{\ref{thm:dyadic-triangle-free-extrema}a}\label{eq:dyadic-local-entropy}
\]
For fixed $a,b$, the function $\frac52 C-(C-a)_+-(C-b)_+$ is nondecreasing in $C$, so its maximum on $[0,2a]$ is $4a$ when $2a\le b$ and $m+a$ when $2a\ge b$. The entropy function is concave, with $H(0)=0$, $H(1/2)=1$ and $H(1/3)=\log_2 3-2/3>8/9$ (equivalently $3^9>2^{14}$). Interpolating linearly between $0$ and $1/3$ gives $\frac32H(x)\ge4x$ on that interval; interpolating between $1/3$ and $1/2$ gives $\frac32 H(x)\ge1+x$ there. This proves the claim, including a zero child.

Every full-host dyadic edge is counted in exactly one cross-edge count (at the first differing binary digit). All full-host triangles are counted exactly once in the counts $t$: the two shorter differences of any triangle must be equal powers of two, because their sum is a power of two. At their first differing digit the triangle becomes a unit two-edge path with its endpoints in one child. Moreover
\[
 \sum_{\text{nodes}} mH(a/m)=n\log_2 n
\]
by telescoping $m\log_2 m-a\log_2a-b\log_2b$ over the tree. Since $2a\le mH(a/m)$ by concavity between zero and $1/2$, we also have $e_A\le n\log_2 n$. If $T_A$ is the total number of triangles of $D(A)$, summing~\eqref{eq:dyadic-local-entropy} yields
\[
 3e_A-T_A\le\tfrac32 n\log_2 n+\tfrac12 e_A .
\]
Each dyadic edge belongs to at most three triangles globally, once as the long side and at most twice as a short side. Every triangle must lose an edge in the given triangle-free graph. Hence with $R=e_A-|E(G)|$ we have $T_A\le3R$, giving the displayed bound.

For the matching lower asymptotic, take $A=\{0,\ldots,n-1\}$ and retain precisely the dyadic edges crossing between the multiples of three and their complement. All powers of two are nonzero modulo three, so for each $d=2^j<n$ the number of crossing pairs is $2(n-d)/3+O(1)$. The resulting size is $2\Phi(n)/3+O(\log(2n))=\frac23 n\log_2 n+O(n)$, where $\Phi$ is from Theorem~\ref{thm:dyadic-edge-extremal}. The graph is connected: each multiple of three is connected to the next such multiple by the intermediate offset one or two, when present, and each other vertex is adjacent to its preceding multiple of three. The singleton is immediate.

Finally let $L=n\log_2 n$ along a sequence as in the statement. The main inequality forces $e_A=L-o(L)$. Thus $R=L/3+o(L)$, and the summed inequality and $T_A\le3R$ give $T_A=L+o(L)$. Let $I$ count incidences between host triangles and omitted edges. Then $T_A\le I\le3R$, so $I-T_A=o(L)$ and $3R-I=o(L)$. A triangle with two or three omitted sides contributes at least one to $I-T_A$, and an omitted edge in fewer than three triangles contributes at least one to $3R-I$. The asserted stability follows. All estimates apply to every embedding, not only to a minimum-span embedding.
\end{proof}

\begin{theorem}[Exact induced triangle-free dyadic extremum]\label{thm:dyadic-induced-triangle-free-extrema}
Let $w(j)$ be the number of ones in the binary expansion of $j$ and define
\[
 B(n)=\sum_{0\le j<n}w(j),\qquad B(0)=0.
\]
The exact maximum size of an induced triangle-free dyadic graph of order $n$ is $B(n)$, attained by a connected bipartite graph for every $n\ge1$. In particular the induced maximum is $\frac12n\log_2n+O(n)$, and is exactly $r2^{r-1}$ at $n=2^r$, $r\ge1$.

For an induced triangle-free position set of order $2^r$, equality holds if and only if in its recursive residue splitting, after ignoring nodes with just one nonempty child, every nontrivial split has equally sized children and the cross edges form a perfect matching. In that case the full graph is connected and $r$-regular.
\end{theorem}
\begin{proof}
In the splitting used above, the cross-edge graph must be a matching: two consecutive unit edges would give a triangle because the long edge is automatically present in an induced dyadic graph. Thus its edge count is at most $\min(a,b)$.

The function $B(n)$ is the classical hypercube edge-isoperimetric extremum (see Hart~\cite{Hart1976Cube} for the edge formulation). Here the parity recursion extends the same bound to arbitrary induced triangle-free dyadic graphs, and we include the numerical argument. We first give an elementary binary-weight inequality
\[
 B(a+b)\ge B(a)+B(b)+\min(a,b)\qquad(a,b\ge0).
 \tag{\ref{thm:dyadic-induced-triangle-free-extrema}a}\label{eq:dyadic-binary-weight}
\]
The recursions $B(2u)=2B(u)+u$ and $B(2u+1)=B(u)+B(u+1)+u$ follow by pairing even and odd integers. Assume $0<a\le b$ and induct on $a+b$ (a zero argument is immediate). If $a=2u$, $b=2v$, applying induction to $(u,v)$ twice yields excess at least $2u$. If $a=2u$, $b=2v+1$, apply it to $(u,v)$ and $(u,v+1)$, giving excess at least $2u$. If $a=2u+1$, $b=2v$, then $v\ge u+1$; apply it to $(u,v)$ and $(u+1,v)$, obtaining at least $2u+1$. If both are odd, write $a=2u+1$, $b=2v+1$, $u\le v$, and apply induction to $(u,v+1)$ and $(u+1,v)$. Their minimum terms sum to at least $2u$, and the recursion for $B(2(u+v+1))$ supplies an additional one. This proves~\eqref{eq:dyadic-binary-weight}.

By induction along the finite residue tree, each node of size $m=a+b$ has at most $B(a)+B(b)+\min(a,b)\le B(m)$ edges. The upper bound follows. For sharpness, encode the binary digits $\epsilon_i(j)$ of $0\le j<n$ by the integer
\[
 x_j=\sum_{i\ge0}\epsilon_i(j)4^i .
\]
Two such positions have a dyadic difference exactly when their binary digit vectors differ in one coordinate. Indeed their difference has coefficients in $\{-1,0,1\}$. If the least differing coordinate is $i$, its 2-adic valuation is $2i$. If there is also a larger differing coordinate $h$, the absolute difference is at least $4^h-\sum_{i\le k<h}4^k>4^i$, and hence is not a power of two. A single differing coordinate gives the dyadic length $4^i$. Thus the induced graph is the usual subgraph of a hypercube on the first $n$ binary integers. For each $j$, exactly $w(j)$ smaller integers adjacent to it are obtained by turning a one into a zero. They all lie in the prescribed range. The graph has exactly $B(n)$ edges, is bipartite by the parity of digit weight and is connected by successively clearing one bits. This establishes exactness without requiring that all induced triangle-free dyadic graphs be hypercube subgraphs.

Counting binary digits gives $B(2^r)=r2^{r-1}$. For general $n$, each digit among the first $\lceil\log_2 n\rceil$ contributes $n/2+O(2^i)$ at its index $i$; summing the errors gives $O(n)$ and proves the asymptotic. Finally the local entropy bound $\min(a,b)\le mH(a/m)/2$ and its strictness when $0<a<b$ show that the total can equal $n\log_2 n/2$ only if every positive split is balanced and every cross matching has maximum size. Conversely these conditions give equality by telescoping. At order $2^r$ each vertex participates in exactly $r$ nontrivial balanced splits, having one incident cross edge at each; hence the resulting graph is $r$-regular. Connectedness follows recursively because each child is connected and the perfect matching joins the two. The unique isomorphism type and its exact induced span are determined in Theorem~\ref{thm:dyadic-cube-rigidity} below.
\end{proof}

The distinction is strict in the leading term: unrestricted triangle-free dyadic embeddings permit $4/3$ times as many edges asymptotically as induced triangle-free embeddings. This complements the two-template triangle-free extremal result in Section~\ref{nav:sec:fixed-template}: here the positions are arbitrary and the bound concerns the dyadic graph itself, rather than a labeling of its parity extension.

\begin{theorem}[Hypercube rigidity and exact induced dyadic span]\label{thm:dyadic-cube-rigidity}
Let $r\ge0$ and let $A\subset\mathbb Z$ have $2^r$ elements. If $\mathcal D[A]$ is triangle-free and has $r2^{r-1}$ edges (zero for $r=0$), then $\mathcal D[A]$ is isomorphic to $\operatorname{Cube}_r$. Furthermore the minimum span of an induced dyadic embedding of $\operatorname{Cube}_r$ is
\[
 s_2^{\rm ind}(\operatorname{Cube}_r)=1+\left\lfloor\frac{4^{r+1}}{15}\right\rfloor.
\]
In particular, for $n=2^r$ the induced span is $(4/15)n^2+O(1)$, whereas its ordinary dyadic span is $n$.
\end{theorem}
\begin{proof}
The singleton and the two-vertex case are immediate. Call a position set of order $2^r$ extremal if it satisfies the two graph hypotheses in the theorem. For $r\ge1$ normalize an extremal set by translation and division by the largest power of two dividing all position differences. The resulting induced graph is unchanged: dividing by this common power simply subtracts its exponent from every dyadic difference. The normalized set meets both parities. By the equality statement of Theorem~\ref{thm:dyadic-induced-triangle-free-extrema}, the even and odd sets, each divided by two after removal of its parity residue, are extremal sets of order $2^{r-1}$. Cross edges are a perfect matching, and they are exactly the edges of length one. In increasing position order these edges pair the first vertex with the second, the third with the fourth, and so on. Indeed a unit edge cannot skip another position, and all vertices are matched. In particular the even and odd ordered lists correspond in that same order.

Call a normalized extremal set \emph{uniformly oriented} if all lower endpoints of its unit matching have the same parity. We prove the following two forms exhaust the normalized extremal sets of order $2^r$, $r\ge2$, up to translation:
\begin{enumerate}
\item $4Y\cup(4Y+1)$, where $Y$ is any extremal set of order $2^{r-1}$;
\item $4Y\cup\{4y+\epsilon(y):y\in Y\}$, where $Y$ is a normalized uniformly oriented extremal set of order $2^{r-1}$, and $\epsilon(y)=1$ at the lower endpoint and $-1$ at the upper endpoint of each of its unit pairs.
\end{enumerate}
Moreover, the first form is uniformly oriented and the second is not.

Suppose first that the two divided parity sets each meet both parities. Each then has a perfect unit matching in consecutive sorted pairs. In particular the first two positions in each divided set differ by one. Their differences in the original set are both two. Because the original unit matching is order-preserving, these four positions would be four consecutive integers: if the first pair is $x,x+1$, the second is $x+2,x+3$. Three consecutive integers form a triangle in $\mathcal D$, a contradiction. Thus at least one divided parity set lies entirely in one parity. After translation, its original positions may be written $4Y$ with $Y$ extremal of order $2^{r-1}$. Its matching partners have positions $4y+\epsilon(y)$ with $\epsilon(y)\in\{-1,1\}$. These partners, after subtracting one and dividing by two, form the other extremal set
\[
 Z=\{2y+\delta(y):y\in Y\},\qquad
 \delta(y)=\tfrac12(\epsilon(y)-1)\in\{-1,0\}.
\]
Their order agrees with that of $Y$. If $Z$ lies entirely in one parity, then $\delta$ is constant and we obtain the first form, translating by one if necessary.

Otherwise $Z$ has a perfect unit matching in consecutive sorted pairs. For paired $y<y'$ their $Z$ difference is $2(y'-y)+\delta(y')-\delta(y)=1$. Necessarily $y'=y+1$, $\delta(y)=0$ and $\delta(y')=-1$. These pairs exhaust $Y$, which is therefore normalized and its pairs form its whole unit matching (another unit edge would create a triangle). The function $\epsilon$ is consequently as asserted in the second form. For any nonmatching edge of $\mathcal D[Z]$, the difference of its positions is an even power of two, so the two endpoints have the same $\delta$ and their corresponding $Y$ difference is dyadic. It follows that the natural ordered correspondence takes every edge of $\mathcal D[Z]$ to an edge of $\mathcal D[Y]$, including the unit matching. Both graphs are extremal of the same order and hence have the same size. Their edge sets therefore agree under this correspondence. For an edge of $\mathcal D[Y]$ outside its unit matching, this equality forces the endpoints to have the same $\delta$. The two parity subgraphs of $\mathcal D[Y]$ are connected by the preceding equality theorem (singletons are allowed), because each is the extremal graph at the next lower power of two. Hence $\delta$ is constant on each of these parity classes. As every unit pair has signs $+1,-1$ in increasing order, all the lower endpoints of $Y$ must have the same parity. This proves necessity of the second form.

Conversely, in the first form the two parts induce copies of $\mathcal D[Y]$, and cross edges are precisely the unit matching. In the second form, two vertices with equal signs have a dyadic difference in the partner set if and only if their $Y$ difference is dyadic. For opposite signs the divided partner difference is odd, so it is dyadic only when it equals one in absolute value. This occurs precisely on the unit pairs of $Y$, with their inward signs. Since uniform orientation makes each sign constant on a parity class of $Y$, its nonmatching edges are precisely the same-sign dyadic pairs. Thus the partner set induces an isomorphic copy of $\mathcal D[Y]$. The cross edges with $4Y$ are exactly the unit matching, since an odd dyadic difference can only be one and distinct entries of $4Y$ are spaced by at least four. Both forms give the Cartesian product $\mathcal D[Y]\square K_2$, so they are triangle-free and attain the edge bound. In the first form all pairs have the same orientation, while both signs occur in the second. Induction now establishes the isomorphism $\mathcal D[A]\cong\operatorname{Cube}_r$ for every extremal $A$.

For the span calculation let $D_r$ be the minimum diameter $\max A-\min A$ of an extremal set of order $2^r$, and let $U_r$ be the analogous minimum among normalized uniformly oriented extremal sets for $r\ge1$. These minima exist: the base-four digit construction of the preceding theorem is extremal, and the first form produces normalized uniformly oriented sets. A minimum-diameter extremal set is normalized, as division by a common power of two otherwise strictly reduces its diameter. We have $D_0=0$ and $D_1=U_1=1$. In the first form the diameter is $4\operatorname{diam}(Y)+1$. In the second form the extreme members of $Y$ are respectively a lower and an upper endpoint of a unit pair. All partners lie within the endpoints of $4Y$, so its diameter is exactly $4\operatorname{diam}(Y)$. Both constructions are normalized. The exhaustive forms and their converse thus prove, for $r\ge2$,
\[
 U_r=4D_{r-1}+1,\qquad D_r=\min\{4D_{r-1}+1,4U_{r-1}\}.
\]
In particular $D_2=4$. Induction gives $D_{2k} = 4(16^k-1)/15$ for $k\ge1$ and $D_{2k+1}=(16^{k+1}-1)/15$ for $k\ge0$. Indeed $U_{2k}=D_{2k}+1$ and $U_{2k+1}=D_{2k+1}$, as one checks by substitution in the recurrences, starting with $r=1,2$. These values give $D_r=\lfloor4^{r+1}/15\rfloor$. Every induced dyadic embedding of the cube is extremal, and conversely every extremal set is such an embedding by the rigidity assertion. Thus the minimum induced span equals $D_r+1$. Finally the ordinary dyadic span is $2^r$: the binary integer encoding of the cube realizes that span, and injectivity gives the matching lower bound.
\end{proof}

\begin{corollary}[Degree and span separation]\label{cor:dyadic-cube-degree-rigidity}
A nonempty finite induced triangle-free dyadic graph of minimum degree at least $r$ has at least $2^r$ vertices. If it has exactly $2^r$ vertices it is a hypercube and every induced dyadic representation has span at least $1+\lfloor4^{r+1}/15\rfloor$. The same conclusion holds if minimum degree is replaced by average degree.
\end{corollary}
\begin{proof}
For an induced triangle-free graph of order $n$ the parity-splitting bound in Theorem~\ref{thm:dyadic-induced-triangle-free-extrema} gives $2|E|/n\le\log_2 n$ (by $\min(a,b)\le (a+b)H(a/(a+b))/2$ and telescoping). Hence $n\ge2^r$; at equality its edge count is exactly $r2^{r-1}$. Apply Theorem~\ref{thm:dyadic-cube-rigidity}.
\end{proof}

The rigidity and span conclusions concern induced subgraphs of the integer distance graph, not subgraphs of a fixed hypercube as in the classical edge-isoperimetric theorem of Hart~\cite{Hart1976Cube}. In particular the exact quadratic induced span is a different invariant from the ordinary dyadic span used in parity augmentation; it does not imply a quadratic lower bound for the latter.

\subsection{Closure, subdivisions and outerplanar graphs}

\begin{theorem}[Block and Cartesian closure]\label{thm:dyadic-block-product}
A finite graph is dyadically embeddable if and only if each of its blocks is dyadically embeddable, counting bridges as blocks. The analogous assertion holds for induced embeddings into $\mathcal D$. The Cartesian product of any finite collection of dyadically embeddable graphs is dyadically embeddable, and induced embeddability is likewise preserved by Cartesian products. In the noninduced case, for connected factors of spans $M_i=s_2(G_i)$,
\[
 s_2(G_1\square\cdots\square G_d)
 \le M_d\prod_{i<d}2^{\lceil\log_2 M_i\rceil}.
\]
\end{theorem}
\begin{proof}
For blocks, the forward implication is immediate by restriction. Root a block-cutvertex tree. After embedding its initial block, embed each subsequent block at its common cutvertex $v$ with the already embedded graph. Translate the block's copy of $v$ to zero, dilate all its offsets by a sufficiently large power of two, and then translate to the assigned label of $v$. Every other new label avoids the finite set of previously used labels. For inducedness, suppose $b\ne0$ is an old offset relative to $v$ and $a\ne0$ a new offset before dilation. Choose the dilation $2^k>2\max|b|$. Then $2^ka-b$ has the 2-adic valuation of $b$ but absolute value greater than $|b|$, so cannot be a signed power of two. Thus no unintended edge between old and new blocks is introduced. Disconnected components can likewise be separated by first scaling all their internal offsets and then making a sufficiently large translation with nondyadic cross differences: for instance translate by $3\cdot2^k$, choosing $2^k$ larger than twice every absolute cross-offset before translation. A nonzero bounded cross-offset preserves its own valuation, whereas zero cross-offset gives the nondyadic difference $3\cdot2^k$.

For products, place the chosen factor embeddings in $[0,M_i-1]$ and use the mixed-radix map of Theorem~\ref{thm:dyadic-product}, now taking radix $R_i=2^{\lceil\log_2 M_i\rceil}$ for $i<d$. Singleton factors may be omitted. The map is injective, and a single-coordinate edge difference is multiplied by a power of two. The full image is inside an interval of length $M_d\prod_{i<d}R_i$. For induced embeddings choose instead sufficiently large power-of-two radices (the factors may use their induced spans). Specifically, make every higher place value greater than twice the largest possible sum of lower-place offsets. If a difference has nonzero contributions in at least two places, split off its highest-place contribution $H$, leaving a nonzero lower difference $L$ (mixed-radix injectivity guarantees this). The absolute high contribution exceeds $2|L|$, and is divisible by a power of two larger than $|L|$. Thus the valuation of $H+L$ is the valuation of $L$, but $|H+L|>|L|$, excluding a dyadic difference. Differences in just one coordinate are dyadic precisely for factor edges. This proves inducedness.
\end{proof}

\begin{theorem}[Balanced block products with color reuse]\label{thm:dyadic-balanced-block-products}
Let $G$ be a connected graph of order $n\ge1$ and maximum degree at most $D\ge2$. Suppose every simple minor of $G$ is $q$-colorable, and every block of $G$ (including bridges as two-vertex blocks) is an induced subgraph of a finite vertex-transitive graph $F$ that admits an induced dyadic embedding of span $M$. Then $G$ is an induced subgraph of
\[
 F^{\square qD\lfloor\log_2 n\rfloor},
\]
where the zeroth power is a singleton. In particular, it admits an induced dyadic embedding of span at most
\[
 (8M)^{qD\lfloor\log_2 n\rfloor}.
\]
The same conclusion holds when the minor-colorability hypothesis is required only for the quotients in the following construction.
\end{theorem}
\begin{proof}
\emph{Balanced pieces and regions.}
For a connected graph $R$ of order $m\ge2$, use the incidence tree of its vertices and blocks: each original vertex is a node of weight one, each block is a node of weight zero, and incidence means membership. The block-cutvertex tree, with each non-cutvertex attached to its block, is exactly this tree. It has a weighted centroid, namely a node such that every component after its deletion has weight at most $m/2$. Choose a connected piece $S$ as follows. If the centroid is a block node take that block as $S$; if it is a vertex node $v$, take the union of all blocks containing $v$. In the second case there are at most $D$ blocks, since each contributes at least one distinct edge incident with $v$.

Delete the edges of $S$ but retain all vertices of $R$. Each resulting component contains exactly one vertex of $S$: in the incidence tree it consists of that vertex and the branches off the subtree corresponding to $S$. Thus the components are induced, each attached to the rest of $R$ at its unique vertex in $S$. Each has order at most $\lfloor m/2\rfloor$. In the block-centroid case these are precisely the vertex-weight components of the deleted block node; in the vertex-centroid case each component other than the singleton $v$ is contained in one component of the incidence tree minus $v$. The blocks of the components are exactly the blocks not selected for $S$.

Starting with $R=G$, repeat the splitting on every nonsingleton component at each level $i=0,1,\ldots$. Keep singletons as regions with no selected piece. The regions at each level partition $V(G)$, and the last level needing a piece is at most $\lfloor\log_2 n\rfloor-1$. The pieces partition the original blocks, and every edge belongs to exactly one piece. At each level contract every current region to a vertex, suppress loops and duplicate edges, and choose a proper $q$-coloring of the resulting simple minor. Denote a region's color by $c(R)$. In particular, distinct regions containing the ends of an original edge always have different colors at that level.

\emph{The product coordinates.}
Write $H=F^{\square D}$. Each selected piece embeds inducedly in $H$: a single block uses just one factor, while a union of blocks through a common vertex uses one separate factor for each block. In the latter case send the common vertex to the common base tuple and use the appropriate factor for each block, arranging its copy of the common vertex as required by vertex transitivity. Distinct noncentral vertices in different blocks then differ in at least two coordinates. Moreover $H$ itself is vertex-transitive, so any chosen vertex of a piece may be sent to any prescribed vertex of $H$ by composing an embedding with an automorphism.

Allocate one copy of $H$ for each pair $(i,c)$, where $i$ is a level needing a piece and $1\le c\le q$. All pieces selected in color-$c$ regions at level $i$ will reuse this coordinate. To make the assignments consistent, note that the bipartite incidence graph of original vertices and selected pieces is a tree. It is connected, since the pieces cover all edges of the connected graph. A connected union of blocks satisfies $|V(S)|-1=\sum_{B\subseteq S}(|V(B)|-1)$, by the block incidence tree. Summing over the pieces gives $\sum_S (|V(S)|-1)=n-1$, so the incidence graph has one fewer edge than vertices and is a tree. Root it at any original vertex. Give the root an arbitrary product tuple. Traverse the pieces from this root: each piece $S$ has exactly one previously assigned vertex, its entry vertex. In its allocated coordinate $(i,c(R))$, embed the whole piece in $H$ with its entry mapped to the value already assigned there, and let all other coordinates of its vertices equal those of the entry vertex. This is possible by vertex transitivity. Every original vertex receives exactly one tuple in the resulting product. Every graph edge changes just its piece's coordinate, by an edge of that factor.

\emph{Separation of nonedges.}
For two distinct original vertices $u,v$, take a shortest $u,v$-path. Let $i$ be the minimum selection level of a piece containing an edge of this path. Since there are no edges of smaller selection level on the path, it is contained in a single region $R$ at the start of level $i$. It traverses the unique selected piece $S$ of that region from some vertex $x$ to a distinct vertex $y$. The traversal of $S$ is contiguous: the incidence tree of pieces and vertices precludes leaving a piece and reentering at another vertex, and a shortest path cannot revisit a vertex. Hence the endpoint tuples differ in coordinate $(i,c(R))$ by the images of $x,y$ under the induced embedding of $S$. This proves injectivity. If $x,y$ are not adjacent in $S$, these two values are nonadjacent in $H$, so the tuples cannot be adjacent in the product.

If $x,y$ are adjacent in $S$, the path traverses exactly that one edge of $S$ (otherwise replacing the traversal by the edge shortens the path). When the full path consists of this edge it is intended. Otherwise consider the two residual paths, from $u$ to $x$ and from $y$ to $v$, at least one nonempty. Let $j>i$ be the minimum selection level of an edge of their union. At the start of level $j$, each residual path is contained in the region of its endpoint $x$ or $y$, since no residual edge has smaller level. The two regions are distinct because $xy$ was deleted at level $i$ and its ends were in distinct resulting components. They are adjacent in the level-$j$ quotient, so their colors are distinct. Any nonempty traversal at level $j$ in one of the residual paths crosses its region's selected piece between distinct vertices; thus it changes its allocated coordinate. At least one such traversal occurs. The other residual path cannot cancel this change, since if it contributes at level $j$ it uses a different color. We obtain a nonzero difference in a later coordinate as well as the coordinate at level $i$. Thus the two tuples are nonadjacent. This proves inducedness.

\emph{Integer span.}
Normalize the fixed embedding of $F$ to $[0,M-1]$. For its product of $k=qD\lfloor\log_2 n\rfloor$ copies, use the radix $B=2^{\lceil\log_2(4M)\rceil}\le 8M$. For any difference with more than one nonzero coordinate, the highest contribution $A$ has absolute value at least its place value $B^j$, and the nonzero lower contribution $L$ has $|L|<B^j/2$ by the geometric sum. Hence $A+L$ has the $2$-adic valuation of $L$ and larger absolute value than $|L|$, so is not a signed power of two. One-coordinate differences represent just the factor adjacencies. The span is at most $B^k$, proving the asserted bound.
\end{proof}

\begin{lemma}[A small vertex-transitive dyadic host for cycles]\label{lem:dyadic-cycle-transitive-host}
For each integer $b\ge2$ the vertex-transitive graph
\[
 F_b=Q_{2\lfloor\log_2 b\rfloor+2}\square C_5\square K_3
\]
contains induced copies of $K_2$ and every cycle of order at most $b$. It has an induced dyadic embedding with span at most $C b^4$ for an absolute constant $C$. If only even cycles and bridges are needed, the two noncube factors may be omitted.
\end{lemma}
\begin{proof}
First, the path on $m$ vertices embeds inducedly in $Q_{2\lfloor\log_2 m\rfloor}$. Choose a middle vertex, embed the two remaining paths in the same smaller cube by induction, and translate each by bit flips so its endpoint nearest the middle vertex is the zero string. Put the middle vertex at $(00,0)$ and the two path images at prefixes $10$ and $01$. These disjoint prefixes differ in two bits, and the middle vertex is adjacent only to each path's zero string. For $m=1$ the zero-dimensional cube suffices. The recursion uses two bits per halving.

The cycles of orders three, four and five are provided by the factors $K_3$, $Q_2$ and $C_5$. For any $t\ge1$, take an induced path with $t$ edges in the first $2\lfloor\log_2 b\rfloor$ cube coordinates (when the resulting cycle order is at most $b$). In a separate private factor $C_4$ or $C_5$ choose two nonadjacent vertices $a,b'$ at distance two. Use two copies of the base path, one at each private vertex $a,b'$. At one end of the base path connect the copies along one of the two $a,b'$-arcs of the private cycle; at the other end connect along the other arc. These arcs have disjoint interiors and are induced; when the base path has length one, the only equal private coordinates at the opposite ends are $a,b'$, giving precisely the two rail edges. When its length is larger, its ends are not adjacent. All other cross-edges are excluded by the Cartesian adjacency rule and the nonadjacency of $a,b'$. Thus the result is an induced cycle of length $2t+4$ or $2t+5$ respectively. This covers all cycle lengths, using the two additional cube coordinates for the $C_4$ factor.

For the span, the cube of dimension $r$ is inducedly embedded by $\sum_{j=0}^{r-1}x_j4^j$ for binary coordinates $x_j$. For a difference with at least two nonzero signed digits, the least nonzero digit determines the valuation and the largest digit dominates the smaller ones, giving larger absolute value than the least occurring power of four; hence it is not dyadic. The span is at most $4^r$. The cycle $C_5$ embeds inducedly on $0,1,3,7,8$ in cyclic order, and $K_3$ on $0,1,2$. Use constant-size power-of-two radices for these two factors below the cube coordinates as in Theorem~\ref{thm:dyadic-balanced-block-products}. Since $r=2\lfloor\log_2 b\rfloor+2$, the stated $C b^4$ follows. These factors are all vertex-transitive, as is their product.
\end{proof}

\begin{corollary}[Common small parity-template hosts for bounded-degree cacti]\label{cor:dyadic-cactus-common-host}
For every connected cactus $G$ of order at most $n$, maximum degree at most $D\ge2$, and all cycle lengths at most $b\ge2$, the induced dyadic span is at most
\[
 \exp\big(O(D\log(2n)\log(2b))\big).
\]
Moreover there is one connected uniformly prime graph of this order (with an absolute implied constant) admitting at most two templates and containing every such cactus as an induced subgraph. In particular, for fixed $D,b$ the common host order is polynomial in $n$; with no bound on the cycle lengths it is $\exp(O_D((\log(2n))^2))$. Both conclusions include cacti with intersecting cycles and with odd cycles. For bipartite cacti the same construction gives an induced embedding in a hypercube of dimension $O(D\log(2n)\log(2b))$.
\end{corollary}
\begin{proof}
Every simple minor of a cactus is again a cactus or a disjoint union of cacti. Indeed the blocks are edges and cycles; contracting an edge in a cycle shortens it (a triangle becomes an edge after parallel edges are suppressed), and may identify cutvertices but does not create a cycle using more than one resulting block. Deletion preserves the property as well. Such graphs are three-colorable by coloring the blocks successively along their incidence trees. Theorem~\ref{thm:dyadic-balanced-block-products} therefore applies with $q=3$ and $F_b$ from Lemma~\ref{lem:dyadic-cycle-transitive-host}. Its logarithmic span upper bound is $3D\lfloor\log_2 n\rfloor\log(8Cb^4)$. For a bipartite cactus all cycles are even and the abbreviated cube factor suffices. With no cycle-length bound take $b=\max(2,n)$. For the common-host assertion choose an integer $M'$ at least the uniform span bound and take the one-leaf corona of the full dyadic graph on $[0,M'-1]$. This is connected and has order $2M'$; the same two parity templates as in Corollary~\ref{cor:dyadic-common-tree-host} label it. Each induced dyadic embedding of a cactus translates into the core interval, and the induced edges there remain unchanged in the corona.
\end{proof}

The use of the vertex-transitive block host is different from classical induced cubical dimension (see, for example, \cite{CubicalDimensions1988}). The balanced selection of entire blocks avoids a compatibility condition at opposite edges of long cycles, and the coloring of the current quotients prevents cancellation across adjacent regions. Unlike a direct Cartesian product with one factor per block, the number of copies of the common host is logarithmic in the order for bounded degree and bounded minor chromatic number. This construction gives a quasipolynomial bound for unrestricted cycle lengths. Theorem~\ref{thm:weighted-cactus} improves it to polynomial order at fixed degree. The supplementary verifier \texttt{anc/dyadic/verify\_balanced\_cactus.py} tests the construction on all cycle orders from 2 (an edge) to 60 and on 500 reproducibly generated cacti, checking injectivity and every induced adjacency in both the product and integer realizations. The proof does not rely on these finite checks.

\begin{theorem}[Universal edge subdivisions]\label{thm:dyadic-universal-subdivision}
For every finite simple graph $G$, the graph obtained by subdividing every edge exactly once has an induced embedding in $\mathcal D$. More generally, every graph obtained by replacing each edge of $G$ by an internally disjoint path of arbitrary length at least two is dyadically embeddable.
\end{theorem}
\begin{proof}
Index the vertices of $G$ by $0,\ldots,n-1$. In the single-subdivision case use $4^i$ for original vertex $i$ and $4^i+4^j$ for the new vertex on edge $ij$. These are distinct by uniqueness of base-four expansions. For two different sums of distinct powers of four with coefficients in $\{0,1\}$, their difference is $\sum_i\epsilon_i4^i$ with $\epsilon_i\in\{-1,0,1\}$. Its 2-adic valuation is twice the least nonzero index. If more than one coefficient is nonzero, the largest term exceeds the sum of all smaller absolute terms by more than the smallest term. Hence its magnitude is not the power of two prescribed by that valuation. Therefore the difference is dyadic if and only if the two binary coefficient patterns differ in exactly one coordinate. Two original vertices differ in two coordinates; two distinct subdivision vertices differ in two or four coordinates; an original and a subdivision vertex differ in one precisely when incident, and otherwise in three. This proves the induced assertion.

For arbitrary prescribed lengths $\ell_{ij}\ge2$, let $L$ be their maximum (the edgeless case is immediate). Choose an integer $M\ge L$ and use hubs $a_i=2^{Mi}$. Orient every original edge from $i$ to $j$ with $i<j$. Split $a_j$ into exactly $\ell_{ij}-1$ positive powers of two by successive binary halving; their exponents are at least $Mj-(L-2)>M(j-1)$. Traverse from $a_i$ to $a_i+a_j$ by the successive partial sums of these powers, then use the final edge of difference $a_i$ to $a_j$. Every internal label has the bit $Mi$ and a nonempty set of bits in the reserved band $[Mj-(L-2),Mj]$. The bands for different indices are disjoint. Internal labels for different original edges thus cannot coincide, and none is an original hub label; within each path the partial sums increase strictly. All edges have dyadic differences. This proves the second assertion.
\end{proof}

In particular finiteness of parity-template augmentation is not preserved under edge contraction, since contracting one edge of every subdivided path of the single-subdivision graph recovers an arbitrary graph. It is also not a minor-closed property. For connected $G$, every subdivision in the theorem has finite parity augmentation by Theorem~\ref{thm:dyadic-span}.

\subsection{An expansion obstruction to one-prime span}\label{sec:one-prime-expansion}

Bounded degree alone does not guarantee an economical host with two templates, even for graphs for which such a host exists. We prove a span obstruction for integer embeddings with differences that are powers of a single base; importantly, the base is allowed to vary with the graph. The argument combines a radix version of the binary Gray-code encoding with the usual cut inequality for an edge expander.

\begin{theorem}[Expansion forces stretched-exponential one-base span]\label{thm:expander-one-prime-span}
Let $F$ have order $m\ge2$, maximum degree at most $D$, and edge expansion at least $h>0$, meaning that
\[
 |\partial_F A|\ge h\min\{|A|,m-|A|\}\qquad(A\subseteq V(F)),
\]
where $\partial_F A$ is the set of edges with exactly one end in $A$. Suppose $G$ is obtained from $F$ by replacing its edges by internally disjoint paths of lengths in $[1,L]$, for some integer $L\ge1$. Let $b\ge2$ be \emph{any} integer, and suppose $G$ has an injection into the integers of span $M$ in which every edge difference has absolute value a nonnegative integral power of $b$. Put $K=2LD/h$. Then
\[
 m\le e^2(1+\lceil\log_b M\rceil)^K,
 \qquad
 M>b^{(m/e^2)^{1/K}-2}.
\]
In particular, for fixed $D,h,L$ every such span is at least $\exp(c m^{h/(2LD)})$ for all sufficiently large $m$, with $c>0$ independent of the base $b$ and the subdivision lengths.
\end{theorem}
\begin{proof}
Translate the embedding so that its minimum is zero, and put $r=\lceil\log_b M\rceil\ge1$. For a label $x$ write its base-$b$ digits as $x_0,\ldots,x_{r-1}$ in increasing order of place value and put $x_r=0$. Encode it by the vector
\[
 g(x)=(x_0-x_1,x_1-x_2,\ldots,x_{r-1}-x_r)\pmod b
 \quad\in(\mathbb Z/b\mathbb Z)^r.
\]
This map is injective, because the digits are recovered successively starting from $x_r=0$. Give each coordinate the circular distance $d_b(s,t)=\min(|s-t|,b-|s-t|)$ for representatives in $[0,b-1]$, and give the product the sum distance $d_\circ$.

If $y=x+b^j$ is still in the digit range, addition increases the digits modulo $b$ by one in a contiguous run starting at $j$ and ending at the first digit that does not carry, leaving all other digits unchanged. In the difference encoding only the two ends of this run can change: coordinates $j-1$ (when $j>0$) and the final digit position. Each change has circular distance one. Subtraction gives the same estimate by reversing the edge, so
\[
 d_\circ(g(x),g(y))\le2\quad\text{when }|x-y|=b^j.
\]
It follows by the triangle inequality that the restriction of the encoding to the original vertices of $F$ is injective, and that its endpoint distance on each edge of $F$ is at most $2L$. Write $z(v)$ for this encoded vector.

To control pair distances, set $k=\lfloor b/2\rfloor$ and consider all $b$ cyclic intervals of length $k$ in $\mathbb Z/b\mathbb Z$. Two residues at circular distance $t\le k$ belong to opposite sides of exactly $2t$ such intervals: the sets of interval starts containing the first or second residue each have size $k$, and their intersection has size $k-t$. Thus each circular distance is half the sum of the corresponding cut distances. Pull back these cuts, for each of the $r$ coordinates, to vertex subsets $A$ of $F$. For any such cut the mean separation of a uniformly chosen ordered vertex pair is
\[
 \frac{2|A|(m-|A|)}{m^2}
 \le \frac{2}{m}\min(|A|,m-|A|)
 \le \frac{2}{hm}|\partial_F A|.
\]
Summing the cut inequalities with weight $1/2$ yields
\[
 \frac{1}{m^2}\sum_{u,v\in V(F)}d_\circ(z(u),z(v))
 \le \frac{2}{hm}\sum_{uv\in E(F)}d_\circ(z(u),z(v))
 \le \frac{4L|E(F)|}{hm}\le K.
\]
Choose an original vertex $u$ whose mean distance to the other original vertices (including itself) is at most $K$. For each vertex $v$, subtract $z(u)$ from $z(v)$ componentwise modulo $b$. Choose a signed integer representative of each coordinate of smallest absolute value, using a fixed rule in case of a tie. This gives distinct vectors $w_v\in\mathbb Z^r$ and
\[
 \frac1m\sum_v\|w_v\|_1=\frac1m\sum_v d_\circ(z(u),z(v))\le K.
\]
With $t=1/(r+1)$, convexity of $t^x$ and the last inequality imply
\[
 mt^K\le\sum_v t^{\|w_v\|_1}
 \le\sum_{w\in\mathbb Z^r}t^{\|w\|_1}
 =\left(\frac{1+t}{1-t}\right)^r
 =\left(1+\frac2r\right)^r\le e^2.
\]
This proves $m\le e^2(r+1)^K$. Since $M>b^{r-1}$, it gives the stated span bound. Taking $b\ge2$ and absorbing the subtractive constant into the coefficient in the exponent proves the uniform asymptotic form.
\end{proof}

\begin{corollary}[Superpolynomial separation between unrestricted and two-template hosts at degree three]\label{cor:expander-two-template-gap}
There exist absolute constants $c,\alpha,C>0$ and, for every sufficiently large even $m$, a connected bipartite graph $G_m$ of order $n=5m/2$ and maximum degree three with the following properties.
\begin{enumerate}
\item It is inducedly dyadically embeddable, so it has a connected uniformly prime induced host admitting at most two templates.
\item Every uniformly prime graph $J$ of template complexity at most two containing $G_m$ even as a subgraph satisfies $|V(J)|\ge\exp(c n^\alpha)$. This bound is not restricted to parity-dependent templates.
\item There is a connected bipartite uniformly prime induced host of $G_m$ of order at most $Cn$ and maximum degree three, with only tree attachments outside $G_m$.
\end{enumerate}
Moreover, for every sufficiently large order $N$ there exists a connected bipartite uniformly prime graph $H_N$ of order $N$ and maximum degree three which is itself inducedly dyadically embeddable, but for which every uniformly prime host admitting at most two templates has order at least $\exp(c' N^\alpha)$ for an absolute $c'>0$.
\end{corollary}
\begin{proof}
Take a simple cubic expander $F_m$ of order $m$ with a fixed positive edge-expansion bound $h$ for every sufficiently large even $m$. For existence, Friedman's second-eigenvalue theorem~\cite{Friedman2008} gives such simple $3$-regular graphs with second adjacency eigenvalue at most $2\sqrt2+\varepsilon<3$ for a fixed $\varepsilon>0$. For completeness, for $A\subseteq V(F_m)$ subtract the mean from its indicator. The Rayleigh lower bound for the Laplacian gives $|\partial A|\ge(3-\lambda_2)|A|(1-|A|/m)$, so $h=(3-2\sqrt2-\varepsilon)/2>0$ works. In particular the graphs are connected. Let $G_m$ be the graph obtained by subdividing every edge once. It has order $m+3m/2=5m/2$, is bipartite, and has maximum degree three. Theorem~\ref{thm:dyadic-universal-subdivision} provides its induced dyadic embedding and Theorem~\ref{thm:dyadic-span} provides a finite parity-template host.

If a uniformly prime graph $J$ containing $G_m$ has $\tau(J)\le2$, choose an inclusion-minimal cover of size at most two. Theorem~\ref{thm:template-support} confines every edge difference of its templates to a single prime support of size at most one. If the support is empty all differences are one, which can be viewed as powers of two; otherwise let $p$ be the supporting prime. Restricted to $G_m$ any template gives an injection of span at most $|V(J)|$ with powers of the same base $p$ as differences. Apply Theorem~\ref{thm:expander-one-prime-span} with $D=3$, $L=2$ and $\alpha=h/12>0$. Since $n=5m/2$, the lower bound follows with an absolute coefficient $c$ for sufficiently large $n$.

The degree-preserving extension theorem (Corollary~\ref{cor:degree-preserving-extension}) applies to $G_m$ because every subdivision vertex has degree two. It supplies connected bipartite uniformly prime hosts of every order at least $C'_3n$ by attaching trees only; their maximum degree is three. For the fixed host order in the third assertion take $\lceil C'_3n\rceil$. For the last assertion, given $N$ choose the largest even $m$ with $5C'_3m/2\le N$, and use exactly order $N$ in the same extension. Then $m\asymp N$, and $H_N$ inherits the lower bound from its subgraph $G_m$. Its attached trees have bridge blocks only, so Theorem~\ref{thm:dyadic-block-product} and the induced embedding of $G_m$ ensure induced dyadic embeddability of $H_N$. Hence finite two-template hosts exist for these graphs too.
\end{proof}

This provides a degree-three separation without using stars of growing degree or graphs with infinite parity extension cost. In fact the unrestricted extension cost of $H_N$ is zero, while its minimum two-template host order grows stretched exponentially in $N$. The exponent in the lower bound is not claimed to be optimal; Theorem~\ref{thm:dyadic-finite-span} still gives an exponential upper bound in $N$ for the parity-template host order.

\begin{theorem}[Outerplanar graphs and dual-tree height]\label{thm:dyadic-outerplanar}
Every outerplanar graph is dyadically embeddable. More quantitatively, in a maximal outerplanar graph on at least three vertices, fix a boundary edge and root the weak dual tree of the triangular faces at the triangle on this edge. If $h$ is the largest number of faces along a root-to-leaf path of this tree, the graph has a dyadic embedding of span at most $2^h+1$.
\end{theorem}
\begin{proof}
A maximal outerplanar graph is a triangulation of a polygon. Its weak dual, with a vertex for each bounded triangular face and adjacency across internal diagonals, is a tree: it is connected and has one fewer internal diagonal than triangular faces. Assign the chosen boundary edge endpoints $0,2^h$. Its incident triangle has third vertex at the midpoint. Recurse on the two resulting subpolygons along their respective separating edges, omitting a subpolygon with no remaining triangle. At each step assign the third vertex of the next face the midpoint of its current interval. These two subintervals partition the old interval with disjoint interiors; the boundary endpoints correspond to the already assigned vertices. Each new midpoint is distinct, and every triangle uses dyadic distances. At depth $h$ the interval before bisection has length at least two, so every coordinate is integral. This gives the claimed embedding. For a general outerplanar graph use its blocks. Every 2-connected outerplane block has an exterior cycle through all its vertices. Triangulating the bounded faces by noncrossing diagonals gives a maximal outerplanar graph on the same vertices. Restricting the midpoint embedding gives an embedding of each such block. Bridges and isolated vertices are immediate; Theorem~\ref{thm:dyadic-block-product} joins the block embeddings.
\end{proof}

\subsection{Exact recognition for generalized theta graphs and three-vertex bipartitions}

A generalized theta graph is the union of internally vertex-disjoint positive-length paths between two fixed distinct hubs, with at most one path of length one (so the graph is simple). Write $a_j$ for the number of these paths of length $j$.

\begin{theorem}[Exact generalized-theta classification]\label{thm:dyadic-theta}
A generalized theta graph is dyadically embeddable if and only if
\[
 a_2\le3\qquad\text{or}\qquad
 a_2=4,\quad a_1=0,\quad a_3\le4.
\]
There is no restriction on the number of paths of any length at least four.
\end{theorem}
\begin{proof}
If there are at least five length-two paths, the two hubs have five common neighbors, impossible by Theorem~\ref{thm:dyadic-biclique-classification}. Four length-two paths force the hub coordinates, after translation and reflection, to be $0,3u$, with $u$ a power of two. Their four common neighbors are exactly $-u,u,2u,4u$, all already occupied. The hubs are not adjacent in $\mathcal D$, so $a_1=0$.

We determine all length-three paths between $0$ and $3u$ avoiding those four occupied coordinates. Their three signed dyadic increments sum to $3u$. If the smallest exponent occurs once, it equals the exponent of $u$ by valuation. A first term in the multiset of $+u$ leaves two larger signed powers summing to $2u$, necessarily $-2u,4u$; a term $-u$ leaves a sum $4u$, necessarily $2u,2u$ or $-4u,8u$. If the smallest exponent occurs twice, the two terms cannot have opposite signs, since the remaining term would have to be $3u$. Combining the equal signed terms produces a power of two; its exponent must be that of $u$ (the third term must have a different exponent, else the sum is zero or a power of two). The resulting possibilities are two copies of $u/2$ and a term $2u$, or two copies of $-u/2$ and a term $4u$. If all three exponents are equal, we obtain three copies of $u$. Thus, after dividing by $u$, the increment multisets are precisely
\[
 \{1,-2,4\},\quad\{-1,2,2\},\quad\{-1,-4,8\},
 \quad\{1/2,1/2,2\},\quad\{-1/2,-1/2,4\},\quad\{1,1,1\}.
\]
Fractional entries require $u\ge2$. Inspecting the permutations of these triples, the internal positions that avoid $-1,1,2,4$ and the hubs are exactly
\[
 (-4,-5),\quad(8,7),\quad(1/2,5/2),\quad(-1/2,7/2).
\]
They are mutually disjoint. This proves necessity of $a_3\le4$ and simultaneously constructs all four possible paths at a sufficiently large even power $u$.

For sufficiency in the first case put hubs at $0,u$, taking $u\ge2$ a sufficiently large power of two. The three common neighbors $-u,u/2,2u$ allow all length-two paths, and the hub difference is dyadic, allowing the optional direct edge. In the second case use hubs $0,3u$, the four common neighbors, and the required subset of the four length-three paths just constructed.

It remains to add the longer paths. In the first case, for a desired length $\ell\ge3$, realize a path of length $\ell-2$ from $0$ to $u$ by splitting its dyadic increment into $\ell-2$ positive dyadic increments. In the second case do the same for $\ell\ge4$, starting with increments $u,2u$ summing to $3u$. Choose $u$ large enough at the outset for all the required halvings. Translate the resulting monotone path by a fresh positive power of two $A$ larger than all previously used absolute coordinates plus the fixed hub distance. Add the two endpoint edges of length $A$ from the original hubs to the translated endpoints. This gives an internally disjoint path of length $\ell$; repeat with distinct larger powers. All labels are distinct and every edge has dyadic difference.
\end{proof}

\begin{corollary}[Minimal obstructions among generalized theta graphs]\label{cor:dyadic-theta-obstructions}
The minimal forbidden generalized theta graphs, under arbitrary proper subgraph deletion, are $K_{2,5}$, the theta with one direct edge and four length-two paths, and the theta with four length-two paths and five length-three paths. In particular a bipartite generalized theta graph is dyadically embeddable exactly when it contains no $K_{2,5}$ (equivalently, it has at most four length-two paths).
\end{corollary}
\begin{proof}
The three graphs and their minimality follow from Theorem~\ref{thm:dyadic-theta}: deleting an edge either removes the direct edge or breaks one path, leaving a theta with allowed parameters and possibly attached paths at the hubs. Such paths can be embedded by the block-closure theorem. Every proper subgraph of one of these graphs is contained in an edge deletion, as every vertex is incident with an edge. Conversely every forbidden profile contains one of the three graphs. In a bipartite theta all path lengths have the same parity, so neither of the two additional obstructions can occur.
\end{proof}

For graphs with a bipartition of size three there are additional configurations, not all of theta form. Let the three vertices on the small side be $v_1,v_2,v_3$. Ignore vertices of degree at most one on the other side. Let $m_{ij}$ count vertices adjacent to exactly $v_i,v_j$, and let $t$ count vertices adjacent to all three. Sort the three $m_{ij}$ in decreasing order into a triple $m$.

\begin{theorem}[Exact bipartite recognition with a side of order three]\label{thm:dyadic-three-hubs}
Such a graph is dyadically embeddable if and only if $t\le2$ and its sorted triple $m$ is componentwise dominated by one of the following maximal triples:
\[
 \begin{array}{c|l}
 t&\text{maximal feasible triples }m\\\hline
 0&(4,4,0),\ (4,3,1),\ (4,2,2),\ (3,3,2)\\
 1&(3,3,1),\ (3,2,2)\\
 2&(2,2,2).
 \end{array}
\]
The classification includes arbitrary degree-one attachments and isolated vertices.
\end{theorem}
\begin{proof}
If $t\ge3$ there is a $K_{3,3}$; if $m_{ij}+t\ge5$ there is a $K_{2,5}$. Both are excluded by Theorem~\ref{thm:dyadic-biclique-classification}. We first analyze $t=0$. If some pair has multiplicity zero, the core consists of theta blocks on a path of hubs (including possible isolated hubs), so is embeddable under precisely the already stipulated bound $m_{ij}\le4$. Otherwise all pair counts are positive. We exclude the three minimal inadmissible triples $(4,4,1),(4,3,2),(3,3,3)$ by elementary distance calculations.

For a pair to have even one common neighbor, the odd part of its distance must be $1$ or $2^j\pm1$ for some positive integer $j$, by the sum and difference representations of two powers. For at least three common neighbors the distance must be $u$ or $3u$ with $u$ a power of two, by Theorem~\ref{thm:dyadic-biclique-classification}. We allow fractional coordinates after normalization by a scale $u$ when obtaining upper bounds; requiring integer coordinates can only remove candidates.

For $(4,4,1)$, two saturated pairs share a hub. Put that hub at zero and the other endpoints at $3u$ and $\pm3v$, with $u,v$ powers of two (reflect and exchange if necessary). Their full common-neighbor sets with zero are respectively
$\{-u,u,2u,4u\}$ and $\pm\{-v,v,2v,4v\}$. They must be disjoint. If the scales have ratio at most four these sets intersect, because the smaller set contains a signed power of the larger scale and the larger contains both signs of it. Thus the ratio is $2^k$ for $k\ge3$. The third hub distance has odd part $3(2^k\pm1)$. Adding or subtracting one from this odd part gives $3\cdot 2^k\pm2$ or $3\cdot2^k\pm4$, each with valuation one or two and magnitude greater than the corresponding power. None is a power of two. Hence the third pair has no common neighbor, a contradiction.

For $(4,3,2)$, put the four-neighbor pair at $0,3u$, and assume the third hub $x$ has three pair-specific common neighbors with zero. This is possible only for $x=\pm3v$ or $x=\pm v$ for a power of two $v$.

In the case $x=\pm3v$, a scale ratio of at least eight excludes all common neighbors of the third pair by the preceding odd-part argument. Equal scales either coincide or have two positions in the intersection of their full neighbor sets, leaving at most two positions for the pair requiring three. If the ratio is two and the signs agree, the two full sets again intersect in two positions. If the signs differ, take the smaller scale $a$ and reflect to put the two nonzero hubs at $3a,-6a$. Their common neighbors are $-5a,2a$, of which $2a$ belongs to both full neighbor sets of the pairs through zero. It is already occupied by the saturated pair, leaving at most one available neighbor for the third pair. If the ratio is four, put the nonzero hubs at $3a,12a$ or $3a,-12a$. Their respective third-pair common-neighbor sets are $\{4a,11a\}$ or $\{-13a,4a\}$. The position $4a$ belongs to both full sets of the pairs through zero, again leaving at most one available third-pair neighbor. These arguments do not depend on which of the two pairs through zero is the saturated one.

In the case $x=\pm v$, write $v/u=2^k$ for an integer $k$. If $k\ge4$, the odd part $2^k\pm3$ of the third distance cannot be $2^j\pm1$: its two neighbors are $2^k\pm2$ or $2^k\pm4$, with valuation one or two and larger magnitude. If $k\le-2$, write $r=-k$; the odd part is $3\cdot2^r\pm1$, whose neighbors are $3\cdot2^r$ or $3\cdot2^r\pm2$, none a power of two. Thus $-1\le k\le3$ remain. For $k=-1$ the full three-neighbor set of $0,x$ contains $\pm u$ with the sign of $x$, already occupied. For $k=0$ the hub itself is already occupied. For $k=1,2$ a positive $x$ is already occupied and a negative $x$ has the occupied common-neighbor position $v$ (the exterior neighbor opposite to $x$). For $k=3$ a negative $x$ gives third distance $11u$, with no common neighbor, whereas positive $x=8u$ has the occupied common-neighbor midpoint $4u$. In every case the required three pair-specific neighbors or the required two third-pair neighbors are impossible.

For $(3,3,3)$ all three hub distances are powers of two or three times powers of two. With the hubs in increasing order, write the two successive distances as $a u,b u$ with $a,b\in\{1,3\}$ if their valuations coincide. Their sum is $2u,4u$ or $6u$. If their valuations differ by $k\ge1$, write the two distances in some order as $a u,b 2^k u$ with $a,b\in\{1,3\}$. The odd part of the sum is $a+b2^k$, necessarily one or three, forcing $a=b=1$ and $k=1$. Thus, up to reflection and scale, the ordered hub triples can only be
\[
 (0,1,2),\quad(0,1,4),\quad(0,3,6),\quad(0,1,3).
\]
Using the full common-neighbor sets for dyadic and three-times-dyadic distances, and removing hub positions, the cardinalities of the unions of all three pair-neighbor sets in these four cases are respectively $6,7,8,5$. (For example in the third case the sets are $\{-1,1,2,4\}$, $\{-2,2,4,8\}$, $\{2,4,5,7\}$.) Each is less than nine, excluding the required nine distinct pair-specific vertices. This completes the exclusions for $t=0$.

For $t=1$ we already have $m_{ij}\le3$. Any triple not dominated by $(3,3,1)$ or $(3,2,2)$ dominates $(3,3,2)$. Deleting one incident edge at the triple vertex turns it into a pair-specific vertex, giving a $t=0$ core dominating $(4,3,2)$ or $(3,3,3)$, already excluded. For $t=2$ the pair bounds $m_{ij}\le2$ suffice once the maximal witness is constructed. Thus all remaining profiles are among the displayed maxima and their componentwise subprofiles.

In addition to these analytical exclusions, \texttt{verify\_dyadic3\_161.py} independently checks the complete profile calculation using the finite span theorem. Indeed the core has order at most $3+3(4-t)+t\le15$. When each hub pair has a common neighbor, a connected embedding can be normalized to hubs $0<a<b<2^{14}$ and edge lengths in $P=\{2^i:0\le i\le13\}$. All three hub distances belong to
$D=\{p+q:p,q\in P,\ p+q<2^{14}\}\cup\{p-q:p,q\in P,\ p>q\}$.
For each of the 3894 eligible hub triples it computes the exclusive pair-neighbor sets $C_{ij}$ and triple-neighbor set $T$. A profile is feasible on those positions precisely when $t\le |T|$ and $\sum_{i<j}(m_{ij}-|C_{ij}|)_+\le|T|-t$, because the exclusive sets are pairwise disjoint and the remaining requests must use the common set. This integer verification is supplementary to the exclusions above.

For explicit witnesses for the maxima, the hub triples $(0,3,9)$ and $(0,3,6)$ have the following exclusive pair sets and shared triple set (all referenced coordinates are distinct within the rows):
\[
 \begin{array}{c|c|c|c|c}
 \text{hubs}&C_{12}&C_{13}&C_{23}&T\\\hline
 (0,3,9)&\{-1,2,4\}&\{8\}&\{5,7,11\}&\{1\}\\
 (0,3,6)&\{-1,1\}&\{-2,8\}&\{5,7\}&\{2,4\}
 \end{array}
\]
Allocate $T$ first to the triple vertices, and then entirely to one pair or split between two pairs, as required. This gives every maximum with all three pairs represented, including $t=1,2$. For $(4,4,0)$ use hubs $(0,3,27)$, with four neighbors $-1,1,2,4$ of the first pair and $-5,11,19,35$ of the last. Deleting coordinates as needed gives all dominated profiles. Leaves may always be attached at distinct, sufficiently large dyadic offsets from their prescribed hubs; isolated vertices can take arbitrary fresh labels. This completes necessity and sufficiency.
\end{proof}

\begin{corollary}[Three further minimal planar bipartite obstructions]\label{cor:dyadic-three-hub-obstructions}
For each of the triples $(4,4,1)$, $(4,3,2)$ and $(3,3,3)$, form the bipartite graph on three hubs with $m_{ij}$ internally disjoint length-two paths between each pair and no other edges. Each of these three graphs has twelve vertices, is planar and bipartite, and is a minimal forbidden subgraph for dyadic embeddability. None contains $K_{2,5}$, $K_{3,3}$ or the eight-vertex obstruction $J$ of Theorem~\ref{thm:dyadic-planar-obstruction}. Together with $K_{2,5}$ and $K_{3,3}$ they are all the minimal forbidden graphs having a bipartition with one side of size at most three.
\end{corollary}
\begin{proof}
Each of the three displayed profiles is inadmissible by Theorem~\ref{thm:dyadic-three-hubs}; decreasing any one positive pair count by one yields an admissible profile. An edge deletion has exactly this effect on the core, leaving at most one additional leaf, so minimality follows. Planarity follows by drawing the three parallel-edge bundles on the sides of a triangle and subdividing each edge. The largest pair multiplicity is four, every nonhub has degree two, and the two sides have sizes three and nine. Thus neither biclique obstruction can occur, and $J$ cannot occur because it requires four vertices in each side of a connected bipartition.

For exhaustiveness, profiles with $t\ge3$ or some $m_{ij}+t\ge5$ already contain one of the biclique obstructions. With $t=0$ and all $m_{ij}\le4$, the three displayed triples are exactly the minimal triples not dominated by the feasible list. With $t=1$ and $m_{ij}\le3$, the only inadmissible profiles dominate $(3,3,2)$; deleting an edge of the triple vertex turns it into a pair vertex, and gives a profile dominating $(4,3,2)$ or $(3,3,3)$. Thus such a graph is not minimal. With $t=2$ and $m_{ij}\le2$, every profile is feasible. Degree-one and isolated vertices do not affect embeddability by the theorem, so cannot be needed for minimality. The case of a side of order less than three is covered by the biclique classification and restriction. This proves the final assertion.
\end{proof}

\section{Planar and bounded-treewidth dyadic obstructions}\label{nav:sec:dyadic-obstructions}

The common-neighbor rigidity of $K_{2,4}$ permits a different kind of obstruction from the bounded hub profiles just classified. In particular it can encode arbitrarily long inconsistent systems of overlaps.

Let $F$ be a finite simple graph of maximum degree at most four. Construct a connected bipartite graph $B(F)$ as follows. One side consists of a common hub $v$ and distinct hubs $h_i$ indexed by $i\in V(F)$. For each edge $ij$ of $F$ put one vertex $w_{ij}$ on the other side adjacent to $v,h_i,h_j$. For each $i$ put $4-\deg_F(i)$ further vertices on the other side, each adjacent precisely to $v,h_i$. Thus every $h_i$ has four neighbors, all adjacent to $v$, and the sets of four neighbors of $h_i,h_j$ intersect in one vertex when $ij\in E(F)$ and otherwise are disjoint. No vertex on the second side is adjacent to more than two of the indexed hubs.

\begin{theorem}[Squared-path reduction]\label{thm:dyadic-squared-path}
For every graph $F$ of maximum degree at most four, $B(F)$ is dyadically embeddable if and only if $F$ admits an injective map $i\mapsto e_i$ to the nonnegative integers satisfying
\[
 ij\in E(F)\quad\Longleftrightarrow\quad
 1\le |e_i-e_j|\le2 .
\]
Equivalently, $F$ must be isomorphic to an induced subgraph of the square of a finite path.

For a connected component this has the following ordering description. Its vertices can be ordered $i_1,\ldots,i_k$ so that all consecutive pairs are edges, all remaining edges join indices at distance two, and the binary sequence recording the presence of the chords $i_j i_{j+2}$ has no substring $101$.
\end{theorem}
\begin{proof}
Translate any embedding of $B(F)$ so that $v$ has label zero. By the exact four-common-neighbor characterization of Theorem~\ref{thm:dyadic-biclique-classification}, the label of $h_i$ must be $3\sigma_i 2^{e_i}$ with $\sigma_i\in\{-1,1\}$ and $e_i\ge0$. Its four neighbors occupy exactly the set
\[
 A_i=\sigma_i\{-2^{e_i},2^{e_i},2^{e_i+1},2^{e_i+2}\}.
\]
If $e_i=e_j$, the signs must differ by injectivity of the hubs; but then the sets intersect in the two positions $\pm2^{e_i}$, contrary to the construction. Thus the exponents are distinct. For distinct exponents the sets intersect if and only if $|e_i-e_j|\le2$: if the larger scale is two or four times the smaller, the smaller set contains a signed power of the larger scale and the larger set contains both signs of it; if the larger is at least eight times the smaller, its least magnitude exceeds the smaller set's greatest magnitude. Since all four positions are used by the corresponding four graph vertices and the embedding is injective, the intersection of the position sets has precisely the cardinality of the graph-neighbor intersection. This proves the necessary exponent representation.

Conversely take such a representation and set $\sigma_i=(-1)^{e_i}$. Use the stated positions for the hubs and their four-neighbor sets. To verify simultaneous consistency, fix $i$ and divide its neighbor positions by $\sigma_i 2^{e_i}$. A hub with exponent $e_i-2,e_i-1,e_i+1,e_i+2$, if present, shares exactly the position $1,-1,2,4$, respectively. This follows by substituting the two scales and opposite signs at odd exponent difference. These four positions are distinct; all other exponents have disjoint neighbor sets. Thus each edge of $F$ can use its unique intersection position, no position is required by three sets, and exactly $4-\deg_F(i)$ positions remain for the private vertices. The hub labels are multiples of three, whereas every neighbor label is a signed power of two, so no hub collides with a neighbor. The labels are integral, injective and realize every required edge.

Finally order a connected exponent set increasingly. Any gap greater than two would separate the component, so the successive gaps $g_j$ are one or two. The only additional possible edges join vertices two positions apart, and their chord indicator $c_j$ is one precisely when $g_j=g_{j+1}=1$. Consequently $101$ cannot occur in the chord sequence. Conversely, given an order of the stated form with no $101$, choose $g_j=1$ if either $c_{j-1}$ or $c_j$ is one, and $g_j=2$ otherwise, treating indices outside the chord sequence as zeros. Every required chord occurs. An unwanted chord $c_j=0$ with $g_j=g_{j+1}=1$ would force $c_{j-1}=c_{j+1}=1$, the forbidden substring. This constructs the required exponents. Different components can be separated by gaps of at least three. The ordering description follows.
\end{proof}

\begin{corollary}[Exact spans for the saturated-overlap family]\label{cor:dyadic-saturated-span}
For any nonempty $F$ satisfying Theorem~\ref{thm:dyadic-squared-path}, normalize an exponent representation to minimum zero and let $E$ be its largest exponent. Let $\epsilon=1$ if the second-largest exponent is $E-1$, and $\epsilon=0$ otherwise (including a single hub). Then
\[
 s_2(B(F))=\min_{\text{such representations}}(5+\epsilon)2^E+1.
\]
In particular, for the ordinary path $F=P_m$ on $m\ge1$ vertices,
\[
 s_2(B(P_m))=
 \begin{cases}
 5\cdot2^{\lfloor3(m-1)/2\rfloor}+1,&m\text{ odd},\\
 6\cdot2^{\lfloor3(m-1)/2\rfloor}+1,&m\text{ even}.
 \end{cases}
\]
\end{corollary}
\begin{proof}
In any embedding, dividing by the smallest scale preserves integrality and all edge differences. At the largest scale $u=2^E$, orient its sign positive by reflection. Its hub and four neighbors include the extrema $-u,4u$. Every other scale at most $u/4$ contributes labels of magnitude at most $u$. If scale $u/2$ occurs, its sign must be negative: equal signs at ratio two would have two common positions, violating the single intersection in $B(F)$. That scale contributes minimum $-2u$; no other label goes farther. Hence the normalized span is exactly $(5+\epsilon)u+1$. Every feasible exponent representation is realized by the alternating signs in the proof of Theorem~\ref{thm:dyadic-squared-path}. Minimizing establishes the first formula.

For $P_m$, the ordered exponents have successive gaps one or two with no two consecutive ones (an extra chord would otherwise occur). The number of gaps equal to one is at most $\lceil(m-1)/2\rceil$, so $E\ge\lfloor3(m-1)/2\rfloor$. Alternating the gaps attains equality. If $m-1$ is even, one can end in a gap two and thus take $\epsilon=0$; if $m-1$ is odd, every minimum-length gap string starts and ends in one, giving $\epsilon=1$. Increasing $E$ by even one cannot improve the result, since $5\cdot2^{E+1}>6\cdot2^E$. The singleton formula also follows from the first assertion.
\end{proof}

\begin{theorem}[No finite forbidden-subgraph characterization, even in planar bipartite graphs]\label{thm:dyadic-infinite-planar-obstructions}
For every integer $m\ge4$ let $G_m=B(C_m)$, where $C_m$ is the ordinary cycle on $m$ vertices. Then $G_m$ is a planar bipartite graph of order $4m+1$ and treewidth at most three, is not dyadically embeddable, and every subgraph missing at least one of the $m$ indexed hubs $h_i$ is dyadically embeddable. In particular every subgraph of order less than $m$ is embeddable. These graphs contain none of $K_{2,5},K_{3,3},J$.

Consequently minimal forbidden planar bipartite subgraphs for dyadic embeddability have unbounded order. There is no finite family of forbidden subgraphs (or of forbidden induced subgraphs) characterizing dyadic embeddability even within the planar bipartite class of treewidth at most three.
\end{theorem}
\begin{proof}
The graph $G_m$ has hubs $v,h_1,\ldots,h_m$, shared vertices $w_i$ adjacent to $v,h_i,h_{i+1}$ (indices cyclic), and two private common neighbors of $v,h_i$ for every $i$. The resulting bipartition has sizes $m+1$ and $3m$, giving order $4m+1$. To draw it in the plane, use the exterior cycle $h_1,w_1,h_2,w_2,\ldots,h_m,w_m,h_1$, put $v$ in its interior, and join $v$ to all $w_i$ radially. In the sector at each $h_i$, insert the two internally disjoint paths of length two from $v$ to $h_i$. The sectors have disjoint interiors, proving planarity. For the treewidth bound, list the $2m$ exterior cycle vertices as $x_1,\ldots,x_{2m}$. A path of bags $\{v,x_1,x_j,x_{j+1}\}$ for $2\le j<2m$ covers the exterior cycle and radial edges, with all occurrences of each vertex forming a connected subpath. For each private vertex $p$ adjacent to $v,h_i$, attach a leaf bag $\{v,h_i,p\}$ to any bag containing $v,h_i$. This is a tree decomposition with bags of size at most four.

A cycle of length at least four cannot be an induced subgraph of the square of a path. Indeed its least exponent would have both its cycle neighbors among the next two integer exponents, which are themselves at distance at most two and hence adjacent. This gives a chord. Theorem~\ref{thm:dyadic-squared-path} therefore excludes $G_m$. On the other hand, deleting any hub $h_i$ gives $B(P_{m-1})$ on the remaining hubs and their incident neighbors, with the shared vertices on the two removed overlap edges now counted as private vertices, plus the two original private neighbors of $h_i$ that are now leaves of $v$. A path is an induced subgraph of a squared path (use successive exponents at distance two). Thus the latter graph is embeddable by Theorem~\ref{thm:dyadic-squared-path} and block closure. Any subgraph missing a hub inherits such an embedding.

Every pair on the hub side has at most four common neighbors, with the four-neighbor pairs exclusively of the form $v,h_i$; any triple there has at most one common neighbor. On the opposite side all degrees are at most three. These properties exclude $K_{2,5}$ and $K_{3,3}$. They also exclude $J$, which requires a pair of vertices on each side having four common neighbors. (Each connected bipartite subgraph has its bipartition determined up to interchange.)

Take any minimal nonembeddable subgraph of $G_m$, which exists since the graph is finite. By the hub-deletion result it must contain every indexed hub, so its order is at least $m$; it is still planar and bipartite. As $m$ is arbitrary, the orders of minimal forbidden subgraphs are unbounded. Alternatively, for any fixed finite proposed test set choose $m$ larger than every order in that set. Every subgraph of $G_m$ of an order in the test set is embeddable, whereas $G_m$ is not. Any valid forbidden family must consist of nonembeddable graphs within the given class (members outside that class cannot be contained in such a graph). This contradicts the proposed characterization. The same small-subgraph conclusion applies to induced subgraphs, proving the final assertion also for forbidden induced subgraphs.
\end{proof}

Thus global overlap constraints, not merely local multiplicity or chromatic restrictions, are essential. Even the planar bipartite restriction does not admit a finite obstruction list. These examples are distinct from the high-density obstructions supplied by the extremal size theorem; here the graphs are planar and have only linearly many edges.

\subsection{Infinite obstructions already at treewidth two}

The four-neighbor construction of Theorem~\ref{thm:dyadic-squared-path} can be relaxed to three prescribed common neighbors per indexed hub.
For a finite simple graph $F$, prescribe $s_i\in\{3,4\}$ for each $i\in V(F)$ with $\deg_F(i)\le s_i$. Define $B_{\mathbf s}(F)$ with a common hub $v$, indexed hubs $h_i$, one shared vertex $w_{ij}$ adjacent to $v,h_i,h_j$ for each $ij\in E(F)$, and $s_i-\deg_F(i)$ private vertices adjacent precisely to $v,h_i$ for each $i$. Write $B_3(F)$ when every $s_i=3$ and $B_4(F)=B(F)$ when every $s_i=4$.

\begin{theorem}[Local arithmetic model and a pathwidth obstruction]\label{thm:dyadic-three-four-overlap}
The graph $B_{\mathbf s}(F)$ is dyadically embeddable if and only if there exist hub positions $x_i$ and sets $A_i$ of selected neighbor positions satisfying:
\begin{enumerate}
\item Each hub has one of the forms
\[
 x_i=\sigma_i2^{e_i}\quad\text{or}\quad x_i=3\sigma_i2^{e_i},
 \qquad \sigma_i\in\{-1,1\},\quad e_i\ge1.
\]
The first is permitted only for $s_i=3$, and then $A_i=\sigma_i\{-2^{e_i},2^{e_i-1},2^{e_i+1}\}$. In the second, $A_i$ is any $s_i$-element subset of
$\sigma_i\{-2^{e_i},2^{e_i},2^{e_i+1},2^{e_i+2}\}$.
\item The $x_i$ are distinct and no $A_i$ contains a hub position. For different $i,j$, $|A_i\cap A_j|=1$ if $ij\in E(F)$ and zero otherwise. No position belongs to three sets.
\end{enumerate}
In the embeddable case $F$ has pathwidth at most four and bandwidth at most fifteen; if $F$ is a forest, its pathwidth is at most three. Independently of embeddability, $B_{\mathbf s}(F)$ has treewidth at most two if and only if $F$ is a forest.
\end{theorem}
\begin{proof}
Translate the common hub to zero. By Theorem~\ref{thm:dyadic-biclique-classification}, every pair with at least three common neighbors has either a dyadic distance or three times a dyadic distance, with exactly the possible common-neighbor sets given there. A dyadic pair has at most three common neighbors. Multiplying all coordinates by two, if necessary, ensures the exponent convention. The remaining conditions express precisely the distinct shared and private vertices. Conversely assign each shared vertex its unique intersection position, and each private vertex one of the remaining positions in its set. The no-triple-intersection and hub exclusions guarantee injectivity, and every prescribed edge is dyadic.

For the pathwidth bound, write $I_i=[a_i,b_i]$ for the integer interval from the least to the greatest exponent among the absolute values of $A_i$. In every template $b_i-a_i\le2$. On each integer $k$ form the bag $X_k=\{i:k\in I_i\}$. Each vertex occurs on an interval of bags, and each edge is covered because its shared position has exponent common to the two intervals. At most four members of $X_k$ have a selected position of magnitude $2^k$, since each of $2^k,-2^k$ belongs to at most two sets. A member of $X_k$ without such a position must be a three-neighbor template of the second kind, using both signs of $2^{k-1}$ and a signed position of magnitude $2^{k+1}$. There is at most one such member, since two would intersect in both signs of $2^{k-1}$. Thus $|X_k|\le5$, proving $\operatorname{pw}(F)\le4$. If $F$ is a forest, a five-member bag is impossible. Each of its five sets has at least three positions, all at exponents between $k-2$ and $k+2$, so there are at least fifteen incidences on at most ten signed positions. At least five positions must occur twice, producing five distinct edges among the five bag vertices (each intersection is simple and no triple intersection is allowed). This contradicts acyclicity. Hence forest overlap graphs have pathwidth at most three.

Each column $e$ has at most four distinct hubs, and sets belonging to exponents differing by more than three cannot intersect because their selected exponents lie in $[e-1,e+2]$. Ordering by exponent gives bandwidth at most $4\cdot4-1=15$. Finally, for forest $F$ the copies of $K_{2,s_i}$ are glued along the edge from $v$ to each shared vertex, in the tree order of each component, with different components glued only at $v$. Each copy has a width-two decomposition with bags consisting of its two hubs and one neighbor, and the decompositions join along the shared edge or vertex. This proves the treewidth upper bound. Conversely a cycle in $F$ yields the alternating cycle of indexed hubs and its shared vertices, with $v$ adjacent to every shared vertex. Contract each cycle shared vertex into the following indexed hub, obtaining a wheel. Contracting the rim to a triangle gives a $K_4$ minor, so the treewidth is at least three.
\end{proof}

\begin{theorem}[Polynomial recognition of mixed common-hub graphs]\label{thm:dyadic-mixed-hub-recognition}
Given $F$ and $\mathbf s$ as above, dyadic embeddability of $B_{\mathbf s}(F)$ can be decided in polynomial time in $|V(F)|$. If $F$ is connected and nonempty, its exact dyadic span can also be found in polynomial time.
\end{theorem}
\begin{proof}
For recognition process each connected component of $F$ separately: its realization can be uniformly scaled to occupy a disjoint exponent band around zero. Conversely a global realization restricts to each component. Let $F$ be connected of order $m\ge1$.

In the model of Theorem~\ref{thm:dyadic-three-four-overlap}, normalize the least hub exponent to one by uniform scaling (every selected exponent is at least the least hub exponent minus one). Connectedness implies that the gap between consecutive occupied columns is at most three. Thus all hub columns lie in $1,\ldots,1+3(m-1)$. Each column has at most four hub positions and a constant number of choices of selected sets.

Process these columns in order. After column $k$, remember the identities and templates of hubs in columns $k-2,k-1,k$, omitting nonexistent columns, and call their vertex set $A$. Other assigned vertices are forgotten. No forgotten vertex can have an unassigned neighbor in $F$, since their columns would differ by more than three. Hence the forgotten set is a union of connected components of $F-A$. Remember which components are forgotten. When $A\ne\varnothing$, connectedness and maximum degree four imply that $F-A$ has at most $4|A|$ nonempty components, since each meets an edge from $A$. When $A=\varnothing$ there is only one component. For fixed active identities there are therefore only a bounded number of such component-selection records, and $|A|\le12$, giving polynomially many states per column.

A transition chooses at most four unassigned identities for the next column and assigns distinct allowed hub positions and neighbor selections. Check all intersection, triple-exclusion and hub/neighbor collision conditions involving the new column and the remembered three columns. All older columns are at distance at least four from the new one: their chosen positions and hub positions cannot collide with new positions, and they cannot require any future edges. Check that every newly forgotten vertex has no unassigned neighbor; recompute the component-selection record. These operations and choices are polynomial per state. Empty columns are allowed. Initialize with no assignments and accept when all vertices have been assigned. The invariant is that all assigned pairs and triples satisfy the local model and forgotten vertices have no future edges. Nothing outside the memory can affect a later test, proving correctness in both directions.

For minimum span also retain the least and greatest occupied coordinates (including zero) and the least valuation of a nonzero occupied coordinate, including all selected neighbor positions. Each has $O(m)$ possible values in this exponent window, so these additional data preserve polynomial complexity. At completion, for extrema $a,b$ and least valuation $g$, dividing the coordinates by $2^g$ gives span $(b-a)/2^g+1$. Every realization can be so divided, and a minimum-span realization after normalization of its least hub exponent is represented in the search. Minimizing this integer over accepting paths gives the exact span. All coordinate values have $O(m)$ bits.
\end{proof}

\begin{lemma}[Arbitrary subdivided claws in the three-neighbor model]\label{lem:dyadic-three-hub-claws}
If every component of a forest $F$ has maximum degree at most three and at most one vertex of degree three, then $B_3(F)$ is dyadically embeddable.
\end{lemma}
\begin{proof}
Such components are paths or subdivisions of a claw. For a path use hubs $3u,3\cdot4u,3\cdot4^2u,\ldots$ with selected sets $\{u,2u,4u\},\{4u,8u,16u\},\ldots$. Consecutive sets meet once, all other pairs are disjoint, and there are no triple intersections.

For a subdivided claw with center $c$, take a sufficiently large power of two $u$, put $x_c=3u$ and $A_c=\{-u,u,2u\}$. For the first arm, in order away from $c$, use positive hubs at scales $2u,8u,32u,\ldots$; at scale $b$ the hub is $3b$ and the set is $\{b,2b,4b\}$. For the second arm use negative hubs at scales $u,4u,16u,\ldots$ with sets $\{-b,-2b,-4b\}$. For the third arm use positive hubs at decreasing scales $u/4,u/16,u/64,\ldots$, with sets $\{b,2b,4b\}$. Truncate the sequences to the arm lengths, taking $u$ so that all scales are integral. The three arms meet the center set only at $2u,-u,u$, respectively. Within each arm successive sets meet once, nonconsecutive sets are disjoint, and distinct arms have disjoint signed positions. All hubs are nonzero multiples of three and all selected coordinates are signed powers of two, so there are no hub collisions. Scale different components into separated exponent bands. The local model proves the claim.
\end{proof}

We recall the lower-bound direction of Scheffler's classical pathwidth criterion for trees~\cite{Scheffler1990Pathwidth}: if a vertex $x$ has three components of $T-x$ each of pathwidth at least $k$, then $\operatorname{pw}(T)>k$. Indeed, suppose a path decomposition has bags of size at most $k+1$. The bags containing $x$ occupy an interval, and the bags meeting a connected component occupy an interval meeting that of $x$. Restricting to each of the three components gives a bag containing $k+1$ of its vertices. This full bag must lie strictly to one side of the interval of $x$. Two full bags are on the same side; the component with the farther full bag must also occur at the nearer full bag, because its occurrence interval reaches that of $x$. This contradicts fullness of the nearer bag.

Construct subcubic trees $T_r$, taking $T_1$ to be an edge and obtaining $T_r$ by joining a new central vertex to one leaf of each of three disjoint copies of $T_{r-1}$. Their orders are $a_1=2$, $a_r=1+3a_{r-1}$, in particular $a_4=67$. For $L\ge1$ let $T_{r,L}$ replace every edge of $T_r$ by a path of length $L$. By induction the branching criterion gives $\operatorname{pw}(T_{r,L})\ge r$: the three components after deleting the new central vertex each contain a subdivided copy of $T_{r-1}$, and the initial tree is a nontrivial path. Pathwidth does not increase upon taking subgraphs, by restriction of a path decomposition.

\begin{theorem}[Unbounded minimal obstructions at treewidth two]\label{thm:dyadic-infinite-tw2-obstructions}
For every integer $L\ge1$, the graph
\[
 G_L=B_3(T_{4,L})
\]
has order $198L+5$, is planar, bipartite, 2-connected and of treewidth two, and contains no $K_{2,4}$ or $K_{3,3}$. It is not dyadically embeddable, but every subgraph of order at most $L$ is dyadically embeddable.

Consequently the orders of minimal forbidden dyadic subgraphs are unbounded already within the planar bipartite, $K_{2,4}$-free class of treewidth at most two. Neither a finite forbidden-subgraph nor a finite forbidden-induced-subgraph characterization is possible even within this class.
\end{theorem}
\begin{proof}
For a tree $F$ on $m$ vertices the nonhub side of $B_3(F)$ consists of $m-1$ shared vertices and $3m-2(m-1)=m+2$ private vertices. The total order is $3m+2$; here $m=1+66L$.

There is a copy of $K_{2,3}$ for each indexed hub $h_i$, with the other hub $v$. Root the tree $F$. Starting with the root copy, each child copy attaches along exactly the single edge $vw_{ij}$ shared with its parent, and has no other old vertices. Planarity is retained by drawing each new planar copy in a face along that edge. For a width-two tree decomposition, use the three bags $\{v,h_i,b\}$ for each $i$ and its three neighbors $b$, linked in a path, and link the two bags containing each shared vertex $w_{ij}$ across its tree edge. The combined bag-index graph is a tree. The common hub occurs in every bag, indexed hubs in their own three bags, shared vertices in exactly the two bags linked across their edge, and private vertices in single bags. Thus all edges and the running-intersection property hold. Each initial $K_{2,3}$ is 2-connected, and gluing along an edge preserves 2-connectivity since at least one common endpoint survives any single vertex deletion. The graph contains a cycle, so its treewidth is exactly two. Each indexed hub has exactly three common neighbors with $v$, and two indexed hubs have at most one common neighbor; the nonhub side has maximum degree three. This excludes both stated bicliques.

If $G_L$ embedded, Theorem~\ref{thm:dyadic-three-four-overlap} would imply $\operatorname{pw}(T_{4,L})\le3$, contradicting $\operatorname{pw}(T_{4,L})\ge4$. On the other hand, let $H$ be a subgraph of order at most $L$ and let $U$ index its retained indexed hubs. In $F=T_{4,L}$ any two degree-three vertices have distance at least $L$. Thus no component of $F[U]$ can contain two such vertices: their unique joining path requires at least $L+1$ vertices. Every component is a path, subdivision of a claw, or singleton. By Lemma~\ref{lem:dyadic-three-hub-claws}, $B_3(F[U])$ embeds. In the graph retaining $v$, the hubs in $U$, and every nonhub, each former shared vertex with exactly one indexed endpoint remaining becomes private, and vertices with no indexed endpoint remaining become leaves of $v$. Thus the retained graph is $B_3(F[U])$ with additional leaves, and it embeds by block closure (for empty $U$ it is a star). The graph $H$ is its subgraph and embeds as well.

The restricted class is closed under subgraphs. Every finite $G_L$ contains a minimal nonembeddable subgraph, which must have order greater than $L$. For any proposed finite forbidden family choose $L$ at least the maximum order of a member. The nonembeddable $G_L$ cannot contain a nonembeddable graph of that order or smaller, contradicting either proposed characterization.
\end{proof}

These examples do not even contain the four-common-neighbor blocks used in the preceding infinite obstructions. The general recognition problem nevertheless remains meaningful.

\subsection{Cones, triangle constructions and series-parallel recognition}

\begin{theorem}[Exact cone criterion]\label{thm:dyadic-cone-ladder}
For any finite graph $F$, its cone $K_1\vee F$ is dyadically embeddable if and only if $F$ is a subgraph of a finite ladder $P_m\square K_2$. For induced embeddings into $\mathcal D$, the analogous equivalence uses induced subgraphs of ladders. In particular dyadic embeddability of the cone requires $\operatorname{pw}(F)\le2$ and $\Delta(F)\le3$.
\end{theorem}
\begin{proof}
Translate the apex to zero. Its neighbors in $\mathcal D$ are precisely $\pm2^k$ for $k\ge0$. Two of the same sign are adjacent exactly when their exponents differ by one; two of opposite signs are adjacent exactly when their exponents coincide, by uniqueness of sum and difference representations of powers of two. Thus the full graph on the neighbors of zero is the one-way infinite ladder, whose rows are signs and columns are exponents. Restrict an embedding of the cone, or conversely embed a finite ladder segment around zero, to obtain the equivalences. The apex already has all prescribed edges, so the induced assertion follows too. A ladder has pathwidth at most two: for successive columns $a_i,b_i$ and $a_{i+1},b_{i+1}$ concatenate the bags $\{a_i,b_i,a_{i+1}\},\{b_i,a_{i+1},b_{i+1}\}$ (one column is immediate). The degree bound is immediate.
\end{proof}

\begin{corollary}[Locally embeddable nonembeddable 2-trees]\label{cor:dyadic-cone-tw2}
For every $L\ge1$ there is a 2-tree of order $21L+2$ that is not dyadically embeddable although every subgraph of order at most $L$ embeds.
\end{corollary}
\begin{proof}
Use the cone over $T_{3,L}$. Its order is $1+(1+21L)=21L+2$ and it is a 2-tree: begin with the edge from the apex to a root, then add each tree vertex along the edge joining its parent to the apex. The cone criterion excludes it because $\operatorname{pw}(T_{3,L})\ge3$. As above, each induced subforest on at most $L$ tree vertices has at most one degree-three vertex per component. Every path or subdivision of a claw embeds into a ladder: put the branching vertex in one row, use the two directions in that row for two arms, and use the rung into the other row followed by either direction for the remaining arm. Choose enough columns; separate different components in disjoint column ranges. Thus the cone over such a subforest embeds, and every subgraph of order at most $L$ is contained in one of these cones.
\end{proof}

\begin{theorem}[Single-exponential recognition by triangular attachments]\label{thm:dyadic-triangle-recognition}
Suppose a graph $G$ of order $n\ge2$ has an ordering starting with an edge such that each later vertex is adjacent to both endpoints of some edge on earlier vertices. Then dyadic embeddability and minimum dyadic span can be determined in $O(3^n\operatorname{poly}(n))$ time. The same holds for induced embeddability and minimum induced span. In particular this applies to all 2-trees.
\end{theorem}
\begin{proof}
Choose such an order and a prescribed witnessing pair for each later vertex. Normalize the first edge to positions $0,1$ by translation, scaling and reflection, allowing dyadic rational coordinates. Given earlier endpoints at $a,b$ with $d=|a-b|=2^j$ for an integer $j$, the only possible common-neighbor coordinates with signed dyadic rational differences are
\[
 \min(a,b)-d,\qquad (a+b)/2,\qquad \max(a,b)+d.
\]
This is the sum and difference calculation in Theorem~\ref{thm:dyadic-biclique-classification}, with the midpoint always available in rational coordinates. Try the three choices, checking injectivity and every required edge to earlier vertices (and nonedges for inducedness). Every actual embedding after normalization follows one of these branches, and any successful branch becomes an integer embedding after multiplication by a sufficiently large power of two.

There are $3^{n-2}$ branches at most. Each step at most doubles the diameter and increases the largest denominator exponent by at most one, so arithmetic uses $O(n)$ bits. At a leaf multiply by the least power of two making all coordinates integral. A smaller scale is impossible for that assignment, since the actual first-edge length must be an integral power of two. Minimizing the resulting span over all successful branches gives the exact answer. If the order is not supplied, test each initial edge and repeatedly add any vertex having two adjacent earlier neighbors. This closure is monotone in the placed set, hence reaches all vertices whenever a suitable order starts at that edge. Preprocessing is polynomial. The defining construction of a 2-tree supplies such an order.
\end{proof}

For a two-terminal series-parallel graph use the standard decomposition from terminal edges by series operations (identifying the second terminal of the first operand with the first of the second) and parallel operations (identifying both corresponding terminals). Apart from these identifications the operands are vertex-disjoint.

\begin{theorem}[Exact terminal-profile recursion for series-parallel graphs]\label{thm:dyadic-sp-profiles}
Let $G$ be a two-terminal series-parallel graph of order $n\ge2$ with an indicated decomposition. Set $M=2^{n-1}$. At each node maintain pairs $(d,S)$ with $d\ne0$, $0,d\in S\subseteq[-M+1,M-1]\cap\mathbb Z$ and $\max S-\min S+1\le M$. The leaf profiles are $(\pm2^j,\{0,\pm2^j\})$ for $0\le j\le n-2$, using the same sign in both places.

At a series node use every pair of operand profiles $(d_1,S_1),(d_2,S_2)$ with
\[
 S_1\cap(d_1+S_2)=\{d_1\}.
\]
Retain $(d_1+d_2,S_1\cup(d_1+S_2))$ subject to the span condition. At a parallel node use every pair having the same terminal difference $d$ and
\[
 S_1\cap S_2=\{0,d\},
\]
retaining $(d,S_1\cup S_2)$ subject to the span condition. The graph embeds exactly when the root profile set is nonempty; its minimum span is the least span of a root profile. In particular this gives a decomposition-based decision criterion for all graphs of treewidth at most two by applying the recursion to their 2-connected blocks.
\end{theorem}
\begin{proof}
A profile represents a realizable injection with first terminal zero, second terminal $d$ and occupied set exactly $S$. At a series node translate the second injection by $d_1$: the sole permitted coincidence is the identified terminal. At a parallel node the two terminal positions must agree and only those positions may coincide. These conditions suffice even if duplicate edges arise, since repeated edges impose the same dyadic constraint. Conversely a global embedding restricts to operand profiles with exactly those intersections. The span check discards no restriction of a global embedding of span at most $M$, since restriction cannot increase span and translation to the first terminal preserves it. A zero terminal difference would violate injectivity. Induction proves the criterion; the finite bound and exact minimization follow from Theorem~\ref{thm:dyadic-finite-span}. Merely tracking terminal distances without occupied sets would not enforce injectivity.

For the final assertion, we explain why a 2-connected graph of treewidth at most two admits a two-terminal decomposition with terminals chosen as the endpoints of any fixed edge $uv$. Root a width-two tree decomposition at a bag containing $u,v$. Remove leaf bags contained in their parents. If a remaining nonroot leaf bag has a vertex not in its parent, that vertex occurs only in this bag, is neither $u$ nor $v$, and has degree at most two. If only the root bag remains and at least three graph vertices remain, take a vertex distinct from $u,v$. By 2-connectivity the chosen vertex has degree exactly two, with neighbors $a,b$. Suppress it, replacing its length-two path by the edge $ab$, retaining a single edge if one already exists. The remaining graph is 2-connected if at least three vertices remain: after deleting any remaining vertex, paths through the suppressed vertex can be shortened via $ab$, or that vertex can be omitted if now a leaf. The remaining bags form a width-two decomposition because the new edge is covered by the chosen bag. The fixed edge $uv$ survives. Iterate to $uv$. Reversing suppressions replaces an edge by a series path or by the parallel composition of the existing edge and that path, according as $ab$ was absent or present before suppression. This supplies the decomposition. Bridges and isolated vertices are immediate, and block closure joins the recognition criteria for the full graph.
\end{proof}

The terminal-profile recursion is exact but its state sets need not be small; it is not a claimed polynomial-time algorithm for arbitrary treewidth-two graphs. In contrast the mixed common-hub family has polynomial recognition, and triangular attachment yields a smaller exponential search bound for full 2-trees.

\subsection{Recognition at bounded domination number}

The dyadic neighborhood of one vertex is a ladder, as in Theorem~\ref{thm:dyadic-cone-ladder}. A union of a fixed number of such neighborhoods also admits a bounded-width description. We use this description to obtain a recognition theorem without any bound on the number or sizes of the components outside a dominating set.

\begin{lemma}[A strip model with bounded exceptions]\label{lem:dyadic-dominating-strip}
Let $A=\{a_1,\ldots,a_k\}$ be a set of distinct integers, $J\ge0$, and let $Q$ be the subgraph of $\mathcal D$ induced by the set
\[
 W=\bigcup_{h=1}^k\{a_h+\epsilon 2^i:0\le i\le J,\ \epsilon\in\{-1,1\}\}\setminus A.
\]
There is a set $X\subseteq W$ of size at most $B_k=40\binom{k}{2}$ such that every vertex of $W\setminus X$ has exactly one neighbor in $A$ in the full graph $\mathcal D$. Write that vertex uniquely as $a_h+\epsilon 2^i$, and regard $(h,\epsilon)$ as its channel and $i$ as its column.

On $W\setminus X$ the full adjacency is the restriction of the following strip graph:
\begin{enumerate}
\item consecutive columns in the same channel are adjacent;
\item the two signs at the same hub and column are adjacent;
\item at the same column and sign, two distinct hubs give adjacent vertices exactly when their hub distance is a power of two.
\end{enumerate}
There are no other edges. In particular $\operatorname{pw}(Q)\le B_k+4k-1$ when $Q$ is nonempty. The exceptional set can be constructed in time polynomial in the number and bit lengths of the candidate coordinates.
\end{lemma}
\begin{proof}
First include in $X$ every candidate adjacent in $\mathcal D$ to two or more hubs. By the common-neighbor bound of Proposition~\ref{prop:dyadic-unrestricted-gap}, these account for at most $4\binom{k}{2}$ positions. Every remaining candidate has a unique hub, exponent and sign. Within a single hub the ladder description follows from Theorem~\ref{thm:dyadic-cone-ladder}.

For two distinct hubs $a,b$ put $d=b-a$ and $v=\nu_2(|d|)$. Include the at most four positions $a\pm2^v,b\pm2^v$ that belong to $W$. Consider a dyadic edge between $x=a+\epsilon2^i$ and $y=b+\eta2^j$ with distinct unique hubs and $i<j$. If $i<v$, the valuation of $y-x$ is $i$. Therefore dyadic adjacency requires $y-x=\pm2^i$ and hence $y-a\in\{0,2^{i+1},-2^{i+1}\}$. The zero case is a hub position, and the other cases give a common neighbor of two hubs, already excluded. The case $i=v$ is already marked.

If $i>v$, adjacency implies
\[
 \eta 2^j-\epsilon 2^i=\pm2^v-d.
\]
For each choice on the right, if it is zero there is no solution with $i<j$. Otherwise its valuation determines $i$, and each of the two choices of $\epsilon$ determines $\eta2^j$. There are at most four such pairs in total, and the same bound holds with the smaller exponent at the other hub. Include both endpoints of all these exceptional edges, at most sixteen positions per unordered hub pair.

It remains to consider $i=j$. At equal signs, the difference is $d$, giving precisely rule 3. At opposite signs, a dyadic adjacency gives a representation of $d$ as a signed sum of $2^{i+1}$ and a power of two. For a fixed nonzero absolute value $|d|$, there is at most one unordered sum representation by two positive powers of two, including equal summands, and at most one positive difference representation. The first follows by binary expansion and the second by valuation. Thus at most four exponents can occur as $i+1$. Each determines at most two opposite-sign edges for the fixed hubs. Include their at most sixteen endpoints. In total the bounds are $4+4+16+16=40$ per unordered hub pair.

After these deletions all edges are exactly as asserted: every edge in the three strip rules has a dyadic difference, so this is an induced description, not merely an upper bound on possible adjacencies. Bags consisting of $X$ together with two consecutive columns of the strip give a path decomposition, with empty columns permitted. For $J=0$ use the sole column instead. Each column contains at most $2k$ vertices, giving the width estimate. All the marked sets can be found by arithmetic tests on the candidate positions and their pairs, and valuations and dyadic differences can be tested on their binary representations.
\end{proof}

\begin{corollary}[Pathwidth and domination]\label{cor:dyadic-domination-width}
Every nonempty dyadically embeddable graph $G$ with domination number $\gamma(G)=k$ satisfies
\[
 \operatorname{pw}(G)\le 40\binom{k}{2}+5k-1.
\]
Moreover, for any dominating set $U$ of size $k$, $\Delta(G-U)\le4k$.
\end{corollary}
\begin{proof}
In an embedding use the coordinates of $U$ as $A$, and take $J$ large enough that every other vertex lies in $W$. Add the $k$ hubs to every bag in Lemma~\ref{lem:dyadic-dominating-strip}; restriction gives a path decomposition of $G$. If $W$ is empty, the single bag of hubs suffices. Each neighbor of an outside vertex in $G-U$ is adjacent to at least one hub. That vertex and the hub, being distinct, have at most four common neighbors in $\mathcal D$. Summing over the hubs proves the degree bound.
\end{proof}

\begin{lemma}[Embedding into bounded-column hosts]\label{lem:dyadic-column-search}
Fix integers $b,w,q,D_0$. Suppose a finite host graph $Q$ consists of a specified set $X$ of size at most $b$ and an ordered sequence of columns of size at most $w$, with edges between nonexceptional vertices only in the same or consecutive columns. Let $P$ be a graph of maximum degree at most $D_0$ with at most $q$ connected components. Prescribe an arbitrary subset of admissible host vertices for each vertex of $P$. Then existence of an injective edge-preserving embedding respecting these domains can be determined in polynomial time, with degree of the polynomial depending only on $b,w,q,D_0$. The same holds when the embedding must also preserve nonadjacency.
\end{lemma}
\begin{proof}
Guess which vertices of $P$, if any, occupy the exceptional positions, keeping their identities and locations throughout. Check domains, distinctness and required adjacencies (and nonadjacencies in the induced case). Sweep the columns in order. After a column is processed the active set $R$ of pattern identities consists of the vertices assigned to the exceptional positions and the current column. Earlier assigned vertices are forgotten. Require that every neighbor of a forgotten vertex be already assigned; this is necessary because nonexceptional vertices in nonconsecutive columns have no edge. Thus the forgotten set is a union of connected components of $P-R$.

There are at most $q+D_0|R|$ components of $P-R$: deleting a single vertex can increase the number of components by at most its degree. Consequently, for fixed active identities, there are only a bounded number of possible records specifying the forgotten set by these components. Retain this record and the active assignments as a state. A transition guesses which unassigned identities occupy the next column, checking domains and all required edge conditions within that column and to the preceding active positions. In the induced case check all corresponding nonedges as well. No edge to a forgotten position can be created, and the required-edge condition at the time of forgetting has already excluded any edge of $P$ to an unassigned identity. Then forget the preceding column and impose the same no-unassigned-neighbor condition on the newly forgotten vertices. Recompute the component record for the new active set. All assigned identities, including forgotten ones, are recoverable from a state, so injectivity is enforced.

Initialize with the guessed exceptional assignments, and accept when every pattern vertex has been assigned. This invariant proves both soundness and completeness of the search. The active size is at most $b+w$, the number of identity choices is polynomial for fixed $b,w$, and the component-selection factor is at most $2^{q+D_0(b+w)}$. Each transition chooses at most $w$ identities. All checks and component computations are polynomial. This proves both versions.
\end{proof}

\begin{theorem}[Polynomial dyadic recognition at bounded domination number]\label{thm:dyadic-domination-poly}
For every fixed $k\ge1$, ordinary and induced dyadic embeddability of graphs of domination number at most $k$ can be decided in polynomial time. A witnessing embedding can also be constructed in polynomial time. This includes arbitrarily many connected components outside a dominating set; in particular no bound on vertex-cover number or cycle rank is assumed.

For connected input graphs with a dominating set $U$ of bounded size such that $G-U$ has a bounded number of components, the minimum dyadic span and the minimum induced dyadic span can additionally be computed in polynomial time whenever finite.
\end{theorem}
\begin{proof}
One may find a dominating set $U$ of size at most $k$ by enumerating subsets of size at most $k$, or take a supplied set. It suffices for the decision and construction assertions to treat connected graphs: restrict to connected components, and conversely translate and dilate their separate integer embeddings to avoid coordinate coincidences and, for induced embeddings, cross edges. This last operation is the disconnected-component argument of block closure. The singleton is immediate. Write $n=|V(G)|\ge2$ and $P=G-U$, and take $k=|U|$ in the bounds below. Reject if $\Delta(P)>4k$, by Corollary~\ref{cor:dyadic-domination-width}.

For both recognition problems it suffices to consider embeddings with graph-edge exponents in $0,\ldots,J$ where $J=2(n-2)$: this follows from Theorem~\ref{thm:dyadic-finite-span} and its minimum-span consequence in Corollary~\ref{cor:dyadic-recognition}. Normalize one hub coordinate to zero. Even if $G[U]$ is disconnected, the auxiliary graph on $U$ joining hubs at graph distance at most three in $G$ is connected. Indeed associate each vertex of $G$ with a hub equal or adjacent to it (a hub is associated with itself); an edge of $G$ connects associated hubs by a walk of length at most three. Fix a spanning tree of this auxiliary graph and a path of length at most three for each tree edge. Enumerate the signed dyadic increments, with exponents at most $J$, on these paths, assigning hub coordinates by summation along the auxiliary tree. At most $3(k-1)$ increments are enumerated, giving at most $(2(J+1))^{3(k-1)}$ placements. The paths need not be disjoint; all genuine embeddings are represented, and any candidate placement is tested for feasibility below, so no consistency assumption on intermediate path vertices is required. Discard placements with hub coincidences or incorrect hub edges (also incorrect hub nonedges in the induced problem).

For a remaining placement $A$ form $W,Q,X$ as in Lemma~\ref{lem:dyadic-dominating-strip}. The domain of a nonhub pattern vertex consists of the candidate positions adjacent to all its prescribed hubs, and in the induced case to exactly those hubs. Every pattern vertex is adjacent to a hub. Any embedding within the exponent bound restricts to an embedding into this finite candidate host that respects these domains.

We now handle unboundedly many components of $P$. For the fixed placement, form the abstract strip with $2k$ channels and all columns $i\ge0$, with precisely the three types of edges of Lemma~\ref{lem:dyadic-dominating-strip}. Give a vertex of this strip the hub identity of its channel. Test each connected component $C$ of $P$ for embeddability into the strip, requiring that each vertex have exactly one prescribed hub and use a channel with that hub identity. For induced recognition require an induced embedding of $C$ into the strip. Call a successful component generic for this placement. This is a polynomial test: for a component of order $m$, the occupied columns in any embedding lie in a range of at most $m$ columns, since every edge changes column by at most one and the component is connected. Translating columns to start at zero preserves the strip, so use the finite $m$-column strip and Lemma~\ref{lem:dyadic-column-search} with $b=0,w=2k,q=1,D_0=4k$. Vertices with multiple prescribed hubs cannot be generic.

A nongeneric component must meet $X$ in any embedding into $Q$. Otherwise the induced strip description on $Q-X$ and the unique hub of each position would supply a generic embedding, in either recognition problem. Reject the hub placement if more than $B_k$ components are nongeneric. If there are at most $B_k$, test their union for an embedding into $Q$ by Lemma~\ref{lem:dyadic-column-search}, with $b=B_k,w=2k,q=B_k,D_0=4k$, retaining the prescribed domains (when the union is empty this test is immediate). Every actual bounded-span embedding passes these tests for its hub placement.

Conversely, suppose these tests succeed. Keep the hubs and the embedding of the nongeneric union. For each generic component translate its strip embedding by a sufficiently large positive number of columns and replace channel $(h,\epsilon)$ at column $i$ by $a_h+\epsilon 2^i$. This gives exactly the required strip adjacency for all sufficiently large columns. Indeed the exceptional coincidences, exceptional extra hub adjacencies and exceptional edges in the proof of Lemma~\ref{lem:dyadic-dominating-strip} involve only finitely many exponents for the fixed hub coordinates, independently of $J$. Taking columns beyond them gives the induced strip without missing channel positions. Alternatively, between distinct hubs and distinct large exponents the fixed difference has valuation smaller than either exponent, precluding a dyadic difference once the exponents are sufficiently large; opposite signs at the same large exponent are handled in the same way.

For any previously assigned position $z$ other than the relevant hub, $a_h-z\ne0$. When $i$ is sufficiently large, $a_h+\epsilon2^i-z$ has valuation $\nu_2(|a_h-z|)$ and absolute value larger than the power of two of that valuation. Thus it is not dyadic and is nonzero. In particular each new generic position has exactly its prescribed hub adjacency and no edge to earlier nonhub components. Repeating at larger columns safely embeds all generic components, and even preserves nonedges for the induced problem. This proves sufficiency. For polynomial witness size, at each step it suffices to start at an exponent with $2^i>2\max_z|a_h-z|+2$ for all hubs and old positions, and above the finitely many exceptional exponents for the hub set. The exceptional exponents from the proof are bounded by a constant plus the maximum bit length of hub differences: each arises from a valuation or a sum or difference of signed powers representing a fixed nonzero integer, whose larger exponent exceeds its logarithm by at most one. A component uses at most its order many successive columns. Thus starting from the enumerated hub and nongeneric coordinates, the largest bit length grows by at most the sum of component orders plus a constant per component, which is polynomial. The guessed assignments and stored search transitions construct the witness.

Finally suppose $P$ has at most $c$ components for a fixed constant $c$. To compute minimum span, do not remove any generic components. Use the bounded finite candidate host $Q$ and Lemma~\ref{lem:dyadic-column-search} directly for all of $P$, now with $q=c$. For each enumerated hub placement try every interval whose two endpoints belong to $A\cup W$ and which contains $A$, restricting the candidate domains to that interval. There are polynomially many intervals; retain the shortest length of any successful test. Every minimum-span embedding is represented by the exponent bound and its actual two extremes occur in $A\cup W$. Conversely a successful test gives an embedding contained in the tested interval. Therefore minimizing its length gives exactly the corresponding minimum span. The separate generic-component placement need not preserve a minimum span when $P$ has unboundedly many components, and no polynomial minimum-span assertion is made in that situation.
\end{proof}

Together, Corollary~\ref{cor:dyadic-domination-width} and Theorem~\ref{thm:dyadic-domination-poly} give a geometric restriction and an algorithmic result for the domination parameter. For example, cones over arbitrarily long paths or ladders have domination number one but unbounded vertex-cover number and cycle rank. The result is a polynomial-time theorem for each fixed domination bound, not a fixed-parameter tractability claim: the degree of the polynomial in the construction depends on that bound.

\section{Computational complexity of dyadic recognition}\label{nav:sec:dyadic-complexity}

The recognition question for general graphs has an exact complexity answer. In fact it remains hard under planarity and strong degree or bipartiteness restrictions. The reductions below use arithmetic copies of the classical three-color equality mechanism. We use the NP-completeness of three-colorability for planar graphs of maximum degree at most four~\cite[Theorems~2.1--2.3]{GareyJohnsonStockmeyer1976}. In both reductions take a planar embedding of the input, computable in polynomial time, and delete isolated vertices. If no edges remain, output a singleton.

Write $D$ for a diamond (two triangles sharing an edge), with the two nonadjacent vertices as terminals, and $B$ for $K_{2,4}$ with its two hubs as terminals. A chain of such gadgets identifies successive terminal vertices, otherwise keeping the copies disjoint. In any dyadic embedding, the two terminals of either gadget receive the same residue modulo three. For $D$ this follows from the two triangles sharing two different colors; for $B$ it follows from the forced hub distance $3\cdot2^k$ of Theorem~\ref{thm:dyadic-biclique-classification}. With terminals at $x,x+3u$, $u$ a power of two, the following complete lists of nonterminal positions realize the respective gadgets:
\[
 D:\quad x+u,x+2u,
 \qquad
 B:\quad x-u,x+u,x+2u,x+4u.
\]
The diamond realization is induced.

\begin{lemma}[Signed arithmetic wires]\label{lem:dyadic-color-wires}
Let distinct integers $a,b$ occur in a finite set of reserved labels $X$. Suppose a signed dyadic sum
\[
 (b-a)/3=\sum_{j=1}^k \sigma_j2^{e_j},
 \qquad \sigma_j\in\{-1,1\},\quad e_j\ge0,
\]
is given with all exponents distinct. There is an embedding of a chain of $2+3k$ links of any one fixed type $D$ or $B$, or more generally of any two-terminal graph with a fixed dyadic embedding having terminal coordinates $0,3$, from $a$ to $b$, avoiding $X$ at every internal vertex. For type $D$ the embedding can be made induced relative to the assigned labels: every dyadic adjacency involving a new label is precisely an adjacency of the wire, including its prescribed edges to the old terminals. For a general link only injectivity and the prescribed edges are required. The required number of links is independent of $X$.
\end{lemma}
\begin{proof}
Let $p_0=a$ and $p_j=a+3\sum_{i\le j}\sigma_i2^{e_i}$. These integers are distinct: a nonempty sum of signed powers with distinct exponents cannot vanish, since its highest power exceeds the sum of all lower powers. They have the same residue modulo three, with $p_k=b$.
 
Take a power of two $A$ larger than twice every difference among the offsets $X\cup\{p_0,\ldots,p_k\}$ and larger than twice their individual magnitudes. Place one link from $a$ to $a+3A$ and one from $b$ to $b+3A$ using scale $A$, and place the prospective intermediate hubs $p_j+3A$. These are distinct. For any chosen link with template labels $h$, use the map $h\mapsto x+hu$ for a step from $x$ to $x+3u$ with $|u|$ a power of two. For a link traversed backwards we may replace every template coordinate $h$ by $3-h$ to put the terminals in the required order. Thus the nonterminals of the two initial links occupy bands $hA$ for $h\ne0,3$, with offsets $a,b$; these bands are disjoint from one another, from $X$, and from the band $3A$ of prospective hubs, by the chosen separation. Whenever both links use the same nonterminal band, their offsets differ by $a-b\ne0$. Thus the initial placements have no collisions.

For each successive pair of prospective hubs $x=p_{j-1}+3A$, $y=p_j+3A$, use a detour with hub sequence
\[
 x,\quad x+3C,\quad y+3C,\quad y,
\]
where $C$ is a fresh power of two larger than twice every absolute offset difference among previously used coordinates and the offsets required in the middle link, also larger than their magnitudes. The two outer links have scale $C$ and the middle link has scale $2^{e_j}$ with sign $\sigma_j$. The outer nonterminals are in bands $hC$ for nonterminal template labels $h$, with offsets drawn from $x,y$; the middle nonterminals and two shifted hubs all lie in band $3C$. All labels in this band are distinct by injectivity of the link template. The separation proves that these placements meet earlier labels only at the specified anchors. Repeat independently for every successive pair, then traverse the last initial link in reverse. The signed steps need not be increasing; distinctness of the prospective hubs is all that was needed. The chain has precisely $2+3k$ links.

For the induced assertion, work with diamonds. At the initial stage the offsets in bands $A,2A$ are $a,b$; within either band they are nonadjacent since $3\mid(b-a)$. In the band $3A$ all prospective hubs have the same residue, so they are mutually nonadjacent. Indeed, if $i\ne j$ and $0<|p-q|<A/2$, the difference $(i-j)A+p-q$ has the $2$-adic valuation of $p-q$ and greater magnitude, so it cannot be dyadic. Thus distinct offsets in different bands are nonadjacent. Equal offsets across bands give only the required edges of the first and last diamond: these offsets must be $a$ or $b$ whenever one band is $A$ or $2A$, and the difference between bands zero and $3A$ is not dyadic even for equal offsets.

At each detour the bands $C,2C$ have precisely the offsets $x,y$, which are nonadjacent within either band. Band $3C$ is the induced middle diamond. Between bands, distinct offsets again give nonedges, while equal offsets give exactly the edges of the two outer diamonds: the middle nonterminal offsets differ from $x,y$ and no dyadic adjacency is possible directly between bands zero and $3C$ even at equal offsets. The previously used set includes all prospective hubs, so this excludes unintended adjacencies to any other part of the construction. Consequently every new adjacency is a wire edge. This proves the lemma.
\end{proof}
\Needspace{5\baselineskip}
\begin{theorem}[Hardness on planar graphs of maximum degree four]\label{thm:dyadic-np-planar-degree4}
Deciding dyadic embeddability is NP-complete, even for planar graphs of maximum degree at most four. Equivalently, deciding whether $\mu_{\rm par}(G)$ is finite is NP-complete for connected graphs in this planar bounded-degree class.
\end{theorem}
\begin{proof}
Membership for both recognition problems follows from Corollary~\ref{cor:dyadic-recognition} and Theorem~\ref{thm:dyadic-block-product}. We construct a single linear-size reduction. A three-colorable input gives an induced embedding, and even an ordinary embedding of the output implies a proper input coloring.

Use the node substitution of~\cite[Theorem~2.3]{GareyJohnsonStockmeyer1976}. Take a path $a,c,d,b$ and a vertex $p$ adjacent to all four path vertices. Add outlets $x_{ab},x_{ac},x_{bd}$ adjacent exactly to the indicated pairs. The five internal degrees are four and the outlet degrees are two. The path alternates the two colors other than that of $p$, forcing all outlets to have the color of $p$. Draw the fan inside $a,p,b,d,c,a$ and place the outlets outside the respective boundary arcs $a,p,b$, $a,c$ and $b,d$. All three outlets are cofacial. An induced realization is
\[
 (p,a,c,d,b)=(0,-2,-4,-8,8),\qquad
 (x_{ab},x_{ac},x_{bd})=(6,-3,24).
\]
Indeed the dyadic pairs among the first five labels give the fan, and the dyadic neighbors of the last three labels within the list are respectively $\{-2,8\},\{-2,-4\},\{8,-8\}$.

For degrees one through four use, respectively, a singleton, the diamond on $0,1,2,3$, this splitter, or two splitters identified at one outlet. The identification has degree four. The remaining outlets are cofacial by placing the two drawings side by side at the common outlet. They have equal color. The dilation at a cutvertex in Theorem~\ref{thm:dyadic-block-product} preserves inducedness and divisibility of the outlet coordinates by three. Translate by multiples of three to fix four templates in $[0,R]$ for an absolute $R$. Assign outlets in cyclic incidence order in each vertex disk.

Number the vertices $1,\ldots,n$ and edges $1,\ldots,m$. Fix $2^K>2(R+2)$ and use respective bases $U_i=3\cdot2^{K+i}$ and $V_j=3\cdot2^{K+n+j}$. For edge $j=uv$ make two occurrences joined by an edge. Join each occurrence to its assigned outlet by a diamond wire. For vertex $i$ with outlet offset $p$, prescribe $2+3k$ links using the $k$ terms in
\[
 (V_j-U_i-p)/3=2^{K+n+j}-2^{K+i}-p/3,
\]
expanding $p/3$ in binary with negative signs. All exponents are distinct, and $k$ is bounded independently of the input. Thus the output order is $O(n+m)$ and wire lengths are fixed before coloring. Route the two chains and the occurrence edge along the old edge. Each diamond has cofacial terminals. Each outlet acquires two edges, internal wire hubs have degree four, and occurrences and diamond nonterminals have degree three.

Any ordinary embedding gives a proper coloring modulo three. The outlets of each variable agree, the wires preserve their residues, and the occurrence edges force distinct endpoint colors. Conversely, given a proper coloring $c$ with values in $\{0,1,2\}$, add $U_i+c(i)$ to template $i$ and place the occurrences at $V_j+c(u),V_j+c(v)$. Their difference has magnitude one or two. Across distinct bases the difference is a nonzero multiple of $3\cdot2^K$ plus an offset of magnitude below $2^{K-1}$. A zero offset gives a nondyadic multiple of three, while a nonzero offset has the valuation of the whole difference and smaller magnitude. This gives an induced disjoint union. Both ends of each wire have the same shift, so Lemma~\ref{lem:dyadic-color-wires} applies with exactly the prescribed length. Reserve all assigned labels at every step. The induced conclusion excludes every unintended adjacency.

To obtain connected outputs join components in a chain by bridges. In each component use the two ends of one occurrence edge, one per incident bridge. A face incident to that edge can be made exterior, and both degrees remain at most four. By Theorem~\ref{thm:dyadic-block-product} the bridges preserve and reflect either embedding property. The equivalence for $\mu_{\rm par}$ follows from Theorem~\ref{thm:dyadic-span}.
\end{proof}

\begin{theorem}[Induced recognition at degree four]\label{thm:dyadic-induced-np-planar}
Induced dyadic recognition is NP-complete even for connected planar graphs of maximum degree at most four.
\end{theorem}
\begin{proof}
The same reduction in Theorem~\ref{thm:dyadic-np-planar-degree4} maps yes-instances to induced embeddings and no-instances to graphs admitting no ordinary embedding. Induced recognition belongs to $\mathsf{NP}$ by Corollary~\ref{cor:dyadic-recognition}.
\end{proof}

There is also a suitable arithmetic inequality gadget within the bipartite class. Unlike the residue-coloring obstruction itself, this gadget enforces inequality of two labels on the \emph{same} bipartition side.

\begin{lemma}[A bipartite inequality gadget]\label{lem:dyadic-bipartite-inequality}
Let $Q$ have three hubs $o,a,b$, one vertex $t$ adjacent to all three, three pair-specific neighbors of $o,a$, three of $o,b$, and one vertex $z$ adjacent exactly to $a,b$. Regard $t,z$ as its terminals. The graph is planar and bipartite, with the two terminals on a common face. In every dyadic embedding the terminals have different residues modulo three. More precisely their absolute difference belongs to
\[
 \{7\cdot2^k,17\cdot2^k:k\ge0\}.
\]
A dyadic embedding with terminal difference seven is given by hubs $(0,3,12)$, common triple vertex $t=4$, pair-specific lists $(-1,1,2)$ and $(-4,8,16)$, and $z=11$.
\end{lemma}
\begin{proof}
Draw the bundles of pair-specific paths on the two sides $oa,ob$ of a triangle and the path through $z$ on the third side. Put $t$ in the central face adjacent to the three hubs. The face bordered by the paths through $z$ and $t$ between $a,b$ shows that the terminals are cofacial. This also proves planarity.

In every embedding the pairs $o,a$ and $o,b$ are saturated four-common-neighbor pairs. Their two full neighbor sets must intersect in exactly one position, that of $t$. Translate $o$ to zero and reflect and interchange $a,b$ if necessary, giving $a=3u,b=\pm3v$ with $v\ge u$ powers of two. Equal scales are forbidden by hub injectivity or a double overlap. Scales with ratio at least eight cannot intersect, while ratio two in the same direction gives two intersections. The remaining cases, using their full four-neighbor sets, are precisely
\[
 \begin{array}{c|c|c|c}
 a&b&t&\text{other common neighbor of }a,b\\\hline
 3u&-6u&2u&-5u\\
 3u&12u&4u&11u\\
 3u&-12u&4u&-13u .
 \end{array}
\]
Indeed the distances in the last pair are $9u,9u,15u$, respectively, each having just two common neighbors by the sum/difference formula of Theorem~\ref{thm:dyadic-biclique-classification}; the displayed other position is the only possible label of $z$. The three terminal differences are $7u,7u,17u$. Neither odd factor is divisible by three. The explicit embedding in the statement uses the second row with $u=1$ and all its labels are distinct.
\end{proof}

To reduce the maximum degree we use a different inequality gadget. Its terminals each have degree two, and it also yields an equality link with the same terminal degrees.

\begin{theorem}[Planar bipartite recognition at degree six]\label{thm:dyadic-np-planar-bipartite}
Ordinary dyadic recognition is NP-complete even for connected planar bipartite graphs of maximum degree at most six. The same holds for deciding finiteness of $\mu_{\rm par}$ on this class.
\end{theorem}
\begin{proof}
\emph{Inequality.} Start with $K_{2,4}$ on hubs $a,b$ and common neighbors $x,y,t,z$. Add a vertex $p$ adjacent to $x,y$ and two vertices $r,s$ with neighborhoods $\{a,p\},\{b,p\}$ respectively. Call this graph $I$, with terminals $t,z$. Draw the four paths between $a,b$ in cyclic order $x,y,t,z$. In the face between the first two paths draw $x,p,y$, then put $r,s$ in the two resulting faces incident with $a,b$ respectively. The face between the last two paths contains both terminals on its boundary. The graph is bipartite with $a,b,p$ on one side and has maximum degree five.

In any embedding normalize $a,b$ to $0,3$ by translation, reflection and division by a power of two. We allow dyadic rational coordinates after division. The common neighbors occupy $-1,1,2,4$ by Theorem~\ref{thm:dyadic-biclique-classification}. That calculation applies also to dyadic rationals by clearing denominators. Equal residues of the original terminal labels would put the normalized pair $t,z$ at $\{-1,2\}$ or $\{1,4\}$, since the scale is prime to three. The complementary pair $x,y$ would then also have equal residues. Reflect about $3/2$ and interchange $a,b$ and $r,s$ if necessary to take $\{x,y\}=\{-1,2\}$. Their full common-neighbor set is $\{-2,0,1,3\}$. Only $-2$ is free for $p$. But $-2$ and $3$ have just the common neighbors $-1,2$, leaving no place for $s$. Indeed five is a sum of two powers only as $1+4$ and cannot be a difference of two powers, even allowing negative exponents. This proves inequality. A realization is
\[
 (a,b,x,y,t,z,p,r,s)=(0,3,-1,1,2,4,-3,-4,5).
\]

\emph{Equality.} Attach a copy of $B$ at $t$ and another at $z$ using these vertices as first hubs. Denote the opposite hubs by $T,Z$. Add two new vertices $h,h'$ each adjacent to both $T,Z$. Call the result $E$ with terminals $h,h'$. Saturation transfers the distinct residues of $t,z$ to $T,Z$. Thus both $h,h'$ receive the third residue. They lie on the same bipartition side and have degree two. The maximum degree is six, attained at $t,z,T,Z$. Draw the two copies of $B$ in the common exterior face at $t,z$, exposing $T,Z$. Draw the two paths between $T,Z$ side by side there, leaving $h,h'$ cofacial. In the realization above take
\[
\begin{array}{c|c}
 \text{hubs}&\text{common neighbors in }B\\ \hline
 2,50&-14,18,34,66\\
 4,52&-12,20,36,68
\end{array}
\qquad (h,h')=(48,51).
\]
The lists are disjoint from one another and from the earlier coordinates. Each copy of $B$ has scale $16$, and the last two vertices have edge lengths $2,4$ and $1,1$ respectively. Subtracting $48$ gives the required template with terminals $0,3$.

\emph{Reduction.} Replace each input edge $j=uv$ by a copy of $I$ with $t,z$ representing its two endpoint occurrences. For each vertex link its successive occurrences in cyclic incidence order, omitting the closing pair, by wires of type $E$. These chains fit inside the old vertex disks, and each $I$ fits along its edge route by cofaciality. Orient the bipartitions so that all occurrences and wire hubs lie on the same side. Each occurrence has degree at most $2+2\cdot2=6$ and each internal wire hub has degree four. All remaining degrees are at most six by construction.

Use bases $V_j=3\cdot2^{6+j}$ for $1\le j\le m$. For occurrences in distinct slots $i,j$ the signed sum $(V_j-V_i)/3$ has two terms, so prescribe eight links per wire by Lemma~\ref{lem:dyadic-color-wires}. The output has linear order. Any embedding gives a consistent residue at all occurrences of each vertex and different residues across every input edge. Conversely, given a proper coloring $c$ with values $0,1,2$, place the two terminals at $V_j+2c(u),V_j+2c(v)$. Apply the map
\[
 q\longmapsto V_j+2c(u)+(c(v)-c(u))(q-2)
\]
to the displayed template of $I$. The multiplier has absolute value one or two. Every offset from $V_j$ has magnitude at most $16$, so the copies are disjoint. The shifts cancel along each wire. Apply the lemma successively, reserving all occupied coordinates. This gives an injective ordinary embedding.

Finally join components in a chain by bridges at a vertex $r$ of one copy of $I$ per component. This vertex starts at degree two and may receive two bridges on an exterior face. Flip successive bipartitions as needed. Theorem~\ref{thm:dyadic-block-product} gives equivalence before and after joining, Corollary~\ref{cor:dyadic-recognition} gives membership in $\mathsf{NP}$, and Theorem~\ref{thm:dyadic-span} gives the assertion about $\mu_{\rm par}$.
\end{proof}

The reduction does not establish hardness at treewidth two. In $I$ the triangle on $a,b,p$ subdivided through $t,s,r$ together with the three edges from $x$ to $a,b,p$ gives a subdivision of $K_4$.

\subsection{A fixed-parameter reduction by cycle rank}

Although general recognition is computationally hard, arbitrarily long degree-two segments can be discarded from a suitable bounded core. This yields a fixed-parameter recognition result.

\begin{lemma}[Extension by sufficiently long segments]\label{lem:dyadic-long-segments}
Let $H$ be a dyadically embeddable graph of order $s\ge2$. Fix any collection of pairs of distinct vertices of $H$, allowing repeated pairs. Adjoin to every such pair an internally disjoint path of any prescribed length at least $s+1$, with all new interiors disjoint from $H$ and from each other. The resulting graph is dyadically embeddable.
\end{lemma}
\begin{proof}
By Theorem~\ref{thm:dyadic-finite-span}, each connected component of order $c$ embeds with span at most $2^{c-1}$ (also for singletons). Place component embeddings in successive disjoint intervals. Their total span is at most $2^{s-1}$, since $2^{a-1}+2^{b-1}\le2^{a+b-1}$ for positive integers $a,b$. Thus every difference of distinct labels has positive magnitude below $2^{s-1}$ and can be expressed as the sum of at most $s-1$ positive powers of two.

Scale the entire embedding by a power of two large enough for all the prescribed lengths. For a new path of length $\ell\ge s+1$, between labels $x<y$, use the binary representation of the unscaled difference and the common scale factor. Split the resulting powers by successive halving to obtain precisely $\ell-2$ positive powers summing to $y-x$; this is possible since $\ell-2\ge s-1$ and the initial common scaling can be chosen larger than the number of halvings needed for any path. These increments make a strictly increasing path from $x$ to $y$. Translate the entire path by a fresh power of two $A$ larger than all previously occupied coordinate magnitudes plus the base coordinates, and attach its two translated endpoints to the original endpoints by edges of difference $A$. This gives a path of length $\ell$ with the required fixed endpoints. All interior labels are new and distinct. Repeating independently completes the proof.
\end{proof}

\begin{theorem}[Fixed-parameter tractability in the cyclomatic number]\label{thm:dyadic-feedback-edge-fpt}
For a connected graph $G$ let $k=|E(G)|-|V(G)|+1$ be its cyclomatic number. Dyadic embeddability can be decided in time
\[
 2^{2^{O(k)}}\operatorname{poly}(|V(G)|).
\]
In particular it is fixed-parameter tractable in $k$, and polynomial-time solvable on every class with bounded cyclomatic number.

More explicitly, for each 2-connected block of cycle rank $r\ge2$, there is a subgraph on at most
\[
 1+(2r-3)2^{3(r-1)}
\]
vertices whose dyadic embeddability is equivalent to that of the block. It can be obtained just by retaining its branching vertices and selected full degree-two segments.
\end{theorem}
\begin{proof}
By block closure it is enough to recognize each block. Bridges, singletons and cycle blocks are already embeddable (cycles are outerplanar). Consider a 2-connected noncycle block $G'$ of cycle rank $r\ge2$. Every vertex has degree at least two. Suppress all degree-two chains, obtaining a connected multigraph on $b$ branching vertices, with $m$ edges representing full internally disjoint segments of positive lengths. A segment cannot return to its own branching vertex, since that would give a cycle separated from the other incident edges by a cutvertex. Thus each segment joins distinct branching vertices; parallel segments are allowed. All kernel vertices have degree at least three, and suppression preserves cycle rank, so
\[
 m-b+1=r,\qquad 2m\ge3b,\qquad
 b\le2(r-1),\quad m\le3(r-1).
\]

Start the retained subgraph $H$ with all $b$ branching vertices (initially isolated), and write $s$ for its current order. While there is an unretained segment of length at most $s$, retain that complete segment and update $s$. Its internal vertices are new and there are at most $s-1$ of them, so the new order is at most $2s-1$. After at most $m$ additions the process stops at a subgraph of order
\[
 s\le1+(b-1)2^m\le1+(2r-3)2^{3(r-1)}.
\]
Every unretained segment has length at least $s+1$. Necessity of embeddability of $H$ follows by restriction. For sufficiency, apply Lemma~\ref{lem:dyadic-long-segments} to all unretained segments between their specified retained endpoints. This realizes the original block, including every original segment length, proving the equivalence.

The segment lengths and greedy retention can be obtained in polynomial time. The finite span recognition method of Corollary~\ref{cor:dyadic-recognition}, applied separately to the components of $H$, takes $2^{O(s\log(s+1))}$ time. Substituting the bound above gives $2^{2^{O(r)}}$. Every block has cycle rank at most that of the original connected graph, and the number of blocks is linear in its order. Combining via block closure proves the stated running time.
\end{proof}

\begin{lemma}[Private-coordinate induced path extension]\label{lem:dyadic-induced-path-extension}
Let $B$ be a finite graph with an induced dyadic embedding, let $A$ be an induced subgraph of $B$, and let $x,y\in V(A)$ be distinct. Suppose that $B$ has an induced $x,y$-path of length $d$. For every $\ell\ge d+4$, the graph obtained from $A$ by adjoining an internally disjoint $x,y$-path of length $\ell$ is induced dyadically embeddable. Finitely many such paths, possibly with repeated endpoint pairs, can be adjoined simultaneously under the respective length bounds. In particular, for a given induced integer embedding of $A$ with endpoint labels $a,b$, one may take $d$ to be the number of ones in the binary expansion of $|a-b|$.
\end{lemma}
\begin{proof}
For each integer $L\ge4$ we first construct an induced dyadic host with two induced paths from $0$ to a common vertex $h$, sharing only their endpoints, whose lengths sum to $L$, with $0,h$ nonadjacent. For $L=4$ the paths are $(0,1,3)$ and $(0,2,3)$; for $L=5$ they are $(0,1,3)$ and $(0,8,7,3)$, using the respective induced integer hosts. The endpoints are $0,3$ in both cases. Additional edges between the two paths do not matter. To increase $L$ by $2r$, take the Cartesian product of the corresponding host with $r$ copies of $K_2$. The common start is $(0,0^r)$ and the common end is $(3,1^r)$. On the first path traverse the original first path at bit vector $0^r$, then turn the bits on one at a time at coordinate $3$; on the second path first turn the bits on at coordinate $0$, then traverse the original second path at bit vector $1^r$. Each route is induced, since a cross-stage edge can occur only at their common stage junction or between consecutive vertices there. The two routes have disjoint interiors since the base paths do, and their bit-changing stages take place at different base endpoints. The endpoints remain nonadjacent. Cartesian closure (Theorem~\ref{thm:dyadic-block-product}) gives an induced dyadic embedding of this host.

Use such a private factor with $L=\ell-d$. In $B$ times this factor, keep $A$ at private coordinate $0$. From $(x,0)$ traverse the first private route with base coordinate $x$, then the given induced base path at private coordinate $h$, then the reverse of the second private route with base coordinate $y$, ending at $(y,0)$. The length is $\ell$. The two private routes overlap only at $0,h$; consequently an edge between their copies at the distinct base coordinates $x,y$ can occur only at $0$ or $h$. At $0$ it belongs to $A$ if present; at $h$ it belongs to the imposed base path if present, because that path is induced. Between the base path and a private route, an edge can occur only at the appropriate end of the base path or at a consecutive step there. Among old vertices a new vertex on a private route is adjacent only to the corresponding endpoint and only on its first step from $0$; a vertex at private coordinate $h$ has no old neighbor, since $h$ is nonadjacent to $0$. This checks every possible cross-edge using the Cartesian adjacency rule.

For several added paths, use a different private factor for each and put all other private coordinates at their zero values. Interiors of distinct new paths differ in at least two coordinates and have no edges between them. The product host remains induced dyadically embeddable by Theorem~\ref{thm:dyadic-block-product}. Finally, for integer labels $a,b$, include in the finite base host the monotone integer path from $a$ to $b$ obtained by adding (or subtracting) the distinct powers in the binary expansion of $|a-b|$. A difference across two or more steps is a sum of distinct powers of two and is not itself a power of two. Thus this base path is induced, giving the asserted value of $d$.
\end{proof}

\subsection{Induced generalized theta graphs and sharp mixed short-path obstructions}

The ordinary theta classification in Theorem~\ref{thm:dyadic-theta} permits arbitrarily many length-three paths between nonadjacent hubs when there are no length-two paths. Induced embeddings have a quite different restriction. In a bipartite graph, the neighbors of any vertex must be independent in the distance graph.

\begin{lemma}[Independent first steps of three-edge paths]\label{lem:dyadic-three-step-independent}
Let $x,y$ be nonadjacent distinct vertices of $\mathcal D$. There are at most six distinct pairwise nonadjacent vertices $u$ such that some induced path of length three from $x$ to $y$ starts with the edge $xu$.
\end{lemma}
\begin{proof}
Translate and reflect to $x=0,y=d>0$, where $d$ is not a power of two. Divide all coordinates by the largest power of two dividing $d$, so the normalized $d$ is an odd integer greater than one. In this normalized argument allow signed powers of two with all integer exponents; this only enlarges the set of candidates. Every induced three-edge path has a sum representation of $d$ by three such signed powers. If its first step is $u$, then $u$ and $d-u$ are respectively dyadic and nondyadic in absolute value, since $u$ is adjacent to $0$ but not to $d$. Also two candidates differing by a signed power must not both be used.

We use the following elementary description of two-term sums. A positive number that is a sum of two signed powers has at most one representation of each of the types sum of positive powers and difference of positive powers, with the order of terms ignored. For a nondyadic integer, the valuation of the number determines the smaller exponent, and binary expansion determines the larger one. Both types occur for a nondyadic integer exactly when its odd part is three: the representations are $a+2a$ and $-a+4a$. For a power $a$ itself the two possibilities are $a/2+a/2$ and $-a+2a$. These descriptions apply without change to integral normalized numbers when fractional powers are allowed.

If a three-term representation of the odd number $d$ contains a negative exponent, its least exponent occurs at least twice. Opposite signs at that least exponent would cancel, leaving a single power, which is impossible. Three terms at the same negative exponent cannot sum to an odd integer. Combining the two equal signed terms therefore leaves a two-term representation of $d$, in which the least exponent is zero. In fact the combined exponent must be zero: if the remaining two exponents were equal, their sum would be zero or dyadic, and if different, their least exponent is the valuation of $d$. Since the original least exponent was negative, the combined exponent is zero and the original exponent is $-1$. If no negative exponent occurs, either the least exponent zero occurs once, yielding one term $\epsilon\in\{1,-1\}$ and two positive-exponent signed powers summing to $d-\epsilon$, or all three exponents are zero, possible only for $d=3$ under our assumptions.

First suppose $d$ has no two-term representation. For each $\epsilon\in\{1,-1\}$, the positive even number $d-\epsilon$ is not dyadic, and its two-term representations supply at most two possible terms in the unique-representation case. In the double-representation case their union consists of $-a,a,2a,4a$, whose dyadic adjacency graph contains the path in this displayed order. At most two of those four terms can belong to an independent set. Thus each sign choice supplies a set with independence number at most two (or the empty set). The remaining candidate terms $1,-1$ are adjacent to each other. Taking the union, an independent set of possible first terms has size at most $2+2+1=5$.

Now suppose $d$ has a two-term representation, so $d=2^r+\epsilon$ for $r\ge1$ and $\epsilon\in\{1,-1\}$, with $d>1$. If $r\ge4$, there is a unique such representation. Every three-term representation is obtained by splitting either $2^r$ or $\epsilon$ into two signed powers. Indeed, a negative least exponent combines as already described; if the least exponent zero occurs once with sign $\epsilon$, the two remaining terms sum to $2^r$ and give the two splittings just described. If it has sign $-\epsilon$, the two remaining terms sum to $2^r+2\epsilon$. The odd part $2^{r-1}+\epsilon$ is neither one nor three, so the unique two-term representation of this latter sum is $2^r+2\epsilon$. This splits $\epsilon$ as $-\epsilon+2\epsilon$. A split of a signed power $t$ has the forms $(t/2,t/2)$ and $(-t,2t)$. In an induced path the split terms cannot occur consecutively, since their sum is a signed power, giving a chord. Thus splitting either term yields at most three path orders (one for the equal halves and two for the unequal terms). There are at most six paths in total, hence at most six possible first steps.

The remaining normalized distances are $d=3,5,7,9$. For transparency the following table gives supersets of the possible first terms after multiplying all coordinates by four. The sets are obtained by taking the terms from the two-term representations of $d-1,d+1$ together with $1,-1$, including the splittings at exponent $-1$ just described, then omitting any term $u$ for which $|d-u|$ is dyadic; the all-equal representation for $d=3$ also satisfies this rule.
\[
\begin{array}{c|l}
4d & \text{candidate first terms after scaling}\\\hline
12 & -16,-8,-2,2,32\\
20 & -16,-8,-4,2,8,32\\
28 & -32,-8,-2,4,8,16,64\\
36 & -32,-4,2,8,16,64
\end{array}
\]
For example at normalized distance seven, the three-term multisets after scaling are $(-2,-2,32),(-4,16,16),(-4,-32,64),(4,-8,32),(4,8,16)$, which give the stated row. The displayed two-term rules exhaust the other three rows in the same way (they do not impose any upper cutoff on the original exponents). Only the row for $4d=28$ has more than six entries, and its entries four and eight are adjacent. Thus its independent subsets also have size at most six. Returning to integral labels cannot create any new candidates. This completes the proof.
\end{proof}

\begin{corollary}[Two local restrictions for induced bipartite embeddings]\label{cor:dyadic-bip-local}
In an induced dyadic embedding of a bipartite graph, two distinct nonadjacent vertices have at most two common neighbors and admit at most six internally vertex-disjoint paths of length three between them. In particular, an induced dyadically embeddable bipartite graph contains no $K_{2,3}$ as a subgraph. Both numerical bounds are sharp.
\end{corollary}
\begin{proof}
For the common-neighbor bound, Theorem~\ref{thm:dyadic-biclique-classification} shows that nonadjacent positions have at most two common neighbors unless their difference is $3u$ for a power $u$ of two. In that case the four common-neighbor positions, after translation and reflection, are $-u,u,2u,4u$. Their dyadic graph is a four-vertex path in this order, so at most two can be chosen in the independent neighborhood of a bipartite vertex. The $K_{2,3}$ exclusion follows since the two hubs in such a subgraph belong to the same part. For length-three paths the hubs have opposite parts. If they are nonadjacent, every such path is induced, because any chord must either join two vertices of the same part or be the hub edge. Distinct internally disjoint paths have distinct first intermediate vertices, and all those vertices form an independent set. Lemma~\ref{lem:dyadic-three-step-independent} applies. Sharpness of the two bounds follows from the explicit constructions in Theorem~\ref{thm:dyadic-induced-bip-theta} below.
\end{proof}

\begin{lemma}[Mixed short paths at nonadjacent hubs]\label{lem:dyadic-nonadjacent-mixed}
Suppose an induced dyadic embedding of a generalized theta graph has nonadjacent hubs. If there are $a_2$ length-two paths, then the sharp upper bounds on the number $a_3$ of length-three paths are
\[
\begin{array}{c|ccc}
a_2&0&1&2\\\hline
\max a_3&6&3&1 .
\end{array}
\]
No such embedding has $a_2\ge3$.
\end{lemma}
\begin{proof}
The intermediate vertices of length-two paths are independent common neighbors of the hubs. By Theorem~\ref{thm:dyadic-biclique-classification}, at most two can be chosen for nonadjacent labels: at distance $3u$ the four common neighbors induce a four-vertex path, and at all other nondyadic distances there are at most two common positions. When $a_2=0$, Lemma~\ref{lem:dyadic-three-step-independent} gives $a_3\le6$, since the first internal vertices of the length-three paths are independent.

If $a_2\ge1$, normalize the hub labels to $0,d$, where $d$ is odd and greater than one, allowing all dyadic rational positions during the upper-bound argument as in that lemma. The two-step representation forces $d=2^r+\epsilon$, $\epsilon\in\{-1,1\}$. If $r\ge4$, every three-term representation of $d$ splits one term of its unique two-term representation $d=t+s$ (proved in Lemma~\ref{lem:dyadic-three-step-independent}). An induced three-edge path splitting $t=t_1+t_2$ must order the increments as $t_1,s,t_2$ or in the reverse split order, as otherwise it has a chord. Its internal positions $t_1,t_1+s$ are adjacent respectively to the common-neighbor positions $t,s$, by differences $t_2,t_1$. The same argument applies to a split of $s$. These are the only common-neighbor positions when $r\ge4$. Thus even one length-two path precludes all length-three paths in this range.

The other normalized distances are $3,5,7,9$. Multiply by four for integral tables. In the table below $c$ is the intermediate vertex of a selected length-two path. The listed pairs $(u,v)$ are exactly the possible internal positions of a length-three route $0,u,v,4d$ compatible with that selected path. Reflection in the midpoint takes a row with common position $c$ to the row at $4d-c$, by $(u,v)\mapsto(4d-v,4d-u)$.
\[
\begin{array}{c|r|l}
4d & c & (u,v)\\\hline
12&-4,16&(2,10)\\
12&4,8&(-2,14),\ (-16,-20),\ (32,28)\\
20&4&(-8,24),\ (32,24),\ (32,28)\\
20&16&(-4,28),\ (-4,-12),\ (-8,-12)\\
28&-4&(8,24),\ (16,24),\ (16,20)\\
28&32&(4,20),\ (4,12),\ (8,12)\\
36&4,32&\varnothing
\end{array}
\]
For exhaustiveness, the three-term representations are obtained by the valuation rules in the proof of Lemma~\ref{lem:dyadic-three-step-independent}: the minimum exponent in the scaled representation is one or two, the negative-exponent case before scaling combines two equal halves of $\pm1$, and the single-zero-exponent case uses the two-term representations of $d-1$ or $d+1$. For each ordering of those triples, keep the distinct positions $0,u,v,4d$ exactly when $u,v,4d$ form the prescribed three steps and $|v|,|4d-u|$ are nondyadic. From these pairs retain those with $u,v$ distinct from and nonadjacent to $c$. This yields the displayed table; for example for $4d=12$ the four induced pairs before the last restriction are $(2,10),(-2,14),(-16,-20),(32,28)$.

Each row for $4d=20,28$ contains three mutually incompatible pairs (every two share an internal vertex or have an unwanted dyadic difference), so at most one pair can be used. For $4d=12$ the middle three listed pairs can all be used, giving the upper bound three with one common position. If two independent common positions are chosen at $4d=12$, the only pair of common positions yielding a nonempty intersection of their lists is $\{-4,16\}$, with one allowed length-three route. The two lists for $4d=20$ are disjoint, as are the two for $4d=28$; distance $36$ supplies none. This proves the asserted upper bounds. The same table gives witnesses for one and two common positions, and for no common position take hubs $0,30$ with internal pairs $(-32,-34),(-4,28),(-1,31),(2,34),(16,14),(64,62)$. Among these fourteen integers the only power-of-two differences in absolute value are the eighteen prescribed edges, as direct subtraction shows.
\end{proof}

\begin{lemma}[Five-cycle paths at adjacent hubs]\label{lem:dyadic-adjacent-four-profile}
In an induced dyadic embedding of a generalized theta graph with adjacent hubs, at most three length-two paths are possible. Conditional on their number $a_2$, the sharp upper bounds on the number $a_4$ of length-four paths are
\[
\begin{array}{c|cccc}
a_2&0&1&2&3\\\hline
\max a_4&4&4&3&0 .
\end{array}
\]
\end{lemma}
\begin{proof}
Normalize the two adjacent hub labels to $0,1$ (allowing dyadic rational positions) and write a length-four path as four signed powers of two with sum one. Its five vertices together with the direct hub edge must induce a five-cycle. In particular, no two consecutive increments have zero or dyadic sum, and neither its first nor its last increment $h$ can have $1-h$ zero or dyadic.

We first show that these four increments have no nonempty zero-sum submultiset. If an opposite pair cancels, the two remaining increments sum to one. Each of those two has dyadic complement to one, so neither can occur first or last. They must therefore be the two middle increments, giving a dyadic chord. If three increments sum to zero, every pair among those three sums to the negative of the third and thus is dyadic. At least two of the three occur consecutively in a word of length four, another chord. A subset of size one or four cannot sum to zero. This proves the claim.

Repeatedly combine equal signed powers into their sum, which is the next signed power of two. An opposite pair at any stage is impossible by the zero-sum claim, since each term represents a disjoint submultiset of the original increments. We end with distinct exponents. All resulting exponents are nonnegative, since otherwise their unique least exponent would be the negative valuation of the sum one. The largest resulting term must be positive, and if its exponent is $M$, obtaining sum one requires precisely the negative terms $-2^{M-1},\ldots,-1$ (with none when $M=0$). Indeed all lower distinct powers have total absolute value at most $2^M-1$, with equality only when all are present with the requisite signs. Thus $M+1\le4$. Each combining step increases an exponent by one, and there are at most three such steps. Every original exponent therefore lies between $-3$ and $3$ inclusive. This bound is independent of the actual hub labels or their original scale.

Multiply the normalized coordinates by eight, so the hubs are $0,8$. The increment set is now
\[
 T=\{\pm1,\pm2,\pm4,\pm8,\pm16,\pm32,\pm64\}.
\]
The following is the complete list of length-four routes with these hub labels and with no chord other than the hub edge. Each row gives the first internal vertex $u$ and the possible remaining pair $(v,w)$, giving the path $0,u,v,w,8$:
\[
\begin{array}{r|l}
u&(v,w)\\\hline
-32&(-48,-56),\ (-40,-56),\ (-40,24)\\
-16&(-48,-56),\ (-20,12),\ (48,40)\\
-4&(-20,-24),\ (-6,10),\ (28,24)\\
-2&(-6,10),\ (14,10),\ (14,12)\\
1&(3,7),\ (5,6),\ (5,7)\\
2&(3,7)\\
32&(28,12)\\
64&(48,40),\ (56,24),\ (56,40)
\end{array}
\]
For a direct arithmetic verification of completeness, take $u\in T$, $v\in u+T$, $w\in8+T$ with $w-v\in T$. Keep the triples with five distinct positions for which $|8-u|,|v|,|8-v|,|w|,|u-w|$ are not powers of two. This gives exactly the displayed rows; these five absences are precisely the nonconsecutive pairs other than the hub edge. The signed-exponent bound proves that this finite table misses no route at any other original power-of-two scale, including scales at which fractional normalized positions need not all be available.

The first internal positions split into four adjacent pairs,
\[
 \{-32,-16\},\quad\{-4,-2\},\quad\{1,2\},\quad\{32,64\}.
\]
At most one of each pair can occur among internally disjoint routes in a theta graph, so $a_4\le4$. The complete common-neighbor set of the adjacent hubs is $\{-8,4,16\}$ (the normalized set is $\{-1,1/2,2\}$), all independent. To count compatible routes with two or three selected common positions, delete every triple in the preceding table having a collision or any dyadic difference between an internal position and a selected common position. For clarity, the remaining sets of first positions are
\[
\begin{array}{l|l}
\text{selected common positions}&\text{possible first positions}\\\hline
\{-8,4\}&-32,-2,64\\
\{-8,16\}&1,2\\
\{4,16\}&-32,-2,64\\
\{-8,4,16\}&\varnothing .
\end{array}
\]
This gives the claimed bounds for $a_2=2$ and $a_2=3$; the general bound four applies when $a_2\le1$. It is immaterial to these upper bounds how many other routes are present. The witnesses in the following theorem verify all four maxima.
\end{proof}

\begin{theorem}[Exact induced classification of generalized theta graphs]\label{thm:dyadic-induced-bip-theta}\label{thm:dyadic-induced-theta-full}
Let a generalized theta graph have $a_j$ internally disjoint paths of length $j$ between its two hubs, with $a_1\le1$. It is induced dyadically embeddable if and only if the applicable row below holds:
\[
\begin{array}{c|c|c|l}
a_1&a_2&\text{short-path restriction}&\text{unrestricted lengths}\\\hline
0&0&a_3\le6&j\ge4\\
0&1&a_3\le3&j\ge4\\
0&2&a_3\le1&j\ge4\\\hline
1&0&a_4\le4&j=3\text{ or }j\ge5\\
1&1&a_4\le4&j=3\text{ or }j\ge5\\
1&2&a_4\le3&j=3\text{ or }j\ge5\\
1&3&a_4=0&j=3\text{ or }j\ge5
\end{array}
\]
All profiles not covered by these rows are forbidden. In each row the lengths declared unrestricted can be prescribed independently and can occur with arbitrary multiplicity.
\end{theorem}
\begin{proof}
Necessity is Lemmas~\ref{lem:dyadic-nonadjacent-mixed} and~\ref{lem:dyadic-adjacent-four-profile}.

\emph{Nonadjacent hubs.} For $a_2=0$, the six length-three routes with hubs $0,30$ and the following internal vertices give the extremal short-path graph:
\[
 (-32,-34),\quad(-4,28),\quad(-1,31),\quad
 (2,34),\quad(16,14),\quad(64,62).
\]
The first coordinates are distinct signed powers with pairwise nondyadic differences, and the last coordinates are a reflection of the first coordinates about fifteen. The two columns have dyadic cross differences only on the six prescribed pairs (absolute values $2,32,32,32,2,2$); all entries are nonadjacent to the opposite hub. The hub distance $30$ is nondyadic, and there is an unused common-neighbor position $-2$. Retain the required number of routes.

For $a_2=1$ and $a_2=2$ use hubs $0,12$ instead. The first case uses common position $8$ and internal pairs
\[
 (-2,14),\quad(-16,-20),\quad(32,28);
\]
the second uses common positions $-4,16$ and the pair $(2,10)$. In each case the entries are distinct, all intended differences are dyadic, and all other differences are nondyadic, by the small-distance table of Lemma~\ref{lem:dyadic-nonadjacent-mixed} and its compatibility checks. Keep as many of the length-three routes as desired. Position $4$ is an unused common neighbor in both cases.

In all three cases write $x,y$ for the hubs and $z$ for the unused common vertex. In a finite dyadic host containing the selected vertices and $z$, the route $x,z,y$ is induced, but $z$ is absent from the selected graph. For each additional length-four path use a private $K_2$ coordinate and the positions
\[
 (x,0),(x,1),(z,1),(y,1),(y,0).
\]
For a length-five path use a private $K_3$ coordinate and the positions
\[
 (x,0),(x,1),(z,1),(z,2),(y,2),(y,0).
\]
The Cartesian adjacency rule verifies inducedness: the hubs in the base are nonadjacent, so no chord joins their copies, and the reserved vertex $z$ has no old copy. A new vertex with base coordinate $x$ or $y$ can meet the old graph only at its identical base coordinate and private zero, giving precisely the intended endpoint edges. For each length at least six use Lemma~\ref{lem:dyadic-induced-path-extension} with the length-two base route through $z$.

\emph{Adjacent hubs.} Use positions $0,8$ for the hubs and include the direct edge. When $a_2\le1$, take the length-four routes with triples
\[
 (-32,-40,-56),\quad(64,56,40),\quad
 (-4,-6,10),\quad(1,3,7).
\]
These four triples are mutually nonadjacent across routes, as checked by subtracting every pair of entries in distinct triples; each triple gives exactly the edges of its route. The common position $16$ has no dyadic difference to any entry of the four triples. Include it when $a_2=1$ and omit it for $a_2=0$. When $a_2=2$, take common positions $4,16$ and length-four triples
\[
 (-32,-40,-56),\quad(-2,-6,10),\quad(64,56,40).
\]
These are pairwise compatible and compatible with both common positions (they are the three rows surviving the two-position restriction in the proof of Lemma~\ref{lem:dyadic-adjacent-four-profile}). When $a_2=3$ take all common positions $-8,4,16$ and no length-four paths. Thus all restricted short-path profiles are realized, and arbitrary subsets of the displayed length-four triples give the smaller values of $a_4$. For every additional length-three path use a private $K_2$ with the route $(x,0),(x,1),(y,1),(y,0)$. The two hubs retain their original edge; the four positions induce exactly this four-cycle. For every length at least five apply Lemma~\ref{lem:dyadic-induced-path-extension} with the base hub edge of length one.

In both types of construction use a different private factor for every added route, with all other private coordinates zero. Each new interior has a nonzero coordinate in its own factor, so distinct new interiors from different paths differ in at least two coordinates and have no Cartesian edges. The product embedding is induced by Theorem~\ref{thm:dyadic-block-product}. All these arguments preserve the direct hub edge precisely when it was prescribed. This proves sufficiency of every row.
\end{proof}

For the bipartite case all path lengths have the same parity. The theorem recovers the sharp even bound $a_2\le2$, the sharp odd bound $a_3\le6$ when there is no direct hub edge, and unrestricted multiplicities of odd paths when the direct edge is present. The mixed-parity restrictions are genuinely additional: for example a single length-two path decreases the nonadjacent-hub length-three bound from six to three, while two such paths decrease it to one.

\begin{corollary}[Eight minimal induced theta obstructions and even-cycle attachments]\label{cor:dyadic-induced-theta-obstructions}
Among generalized theta graphs there are exactly eight minimal forbidden induced graphs, where minimality means that every proper induced subgraph is induced dyadically embeddable. With no direct hub edge the four obstructions have only paths of length two and three, with $(a_2,a_3)$ respectively
\[
 (0,7),\ (1,4),\ (2,2),\ (3,0).
\]
With the direct hub edge the other four have no paths besides that edge and paths of length two and four, with $(a_2,a_4)$ respectively
\[
 (0,5),\ (2,4),\ (3,1),\ (4,0).
\]
All eight are planar; the bipartite obstructions are exactly the first and last of the no-edge list, namely the seven-path length-three theta and $K_{2,3}$. The seven-path graph contains no $K_{2,3}$ even as a noninduced subgraph.

Moreover an arbitrary induced dyadic graph can be enlarged by repeatedly adjoining an even cycle along an existing edge, all its other vertices being new, preserving induced dyadic embeddability. In particular every bipartite outerplanar graph admits an induced dyadic embedding.
\end{corollary}
\begin{proof}
The full classification gives the two lists by taking the componentwise minimal violations of its rows separately for $a_1=0$ and $a_1=1$. Every forbidden generalized theta contains one of the eight induced on the hubs and the internal vertices of the selected short paths. For each obstruction, deleting a hub leaves a tree or union of trees. Deleting an internal vertex leaves a theta with a feasible profile, plus paths attached to its hubs and possibly isolated vertices. Thus block and component closure (Theorem~\ref{thm:dyadic-block-product}) proves embeddability after any single-vertex deletion and hence after every proper induced-subgraph deletion. Each obstruction is planar by drawing its paths in cyclic order. The seven-path graph has no pair on the same bipartition side with more than one common neighbor, as is seen from its two disjoint internal vertices on each path, so it contains no $K_{2,3}$.

For the cycle attachment, retain the old graph at private coordinate zero. For a four-cycle containing an old edge $xy$, its new three-edge route is exactly the private-$K_2$ construction for adjacent hubs in Theorem~\ref{thm:dyadic-induced-theta-full}; this works irrespective of the other old vertices, since a cross-layer edge must keep its base vertex fixed. For larger even cycles the new route has length at least five, so Lemma~\ref{lem:dyadic-induced-path-extension} applies to the existing base edge. Iteration preserves inducedness. Each 2-connected bipartite outerplane block is a dissection of its exterior polygon into even faces. The weak dual of the dissection is a tree, and in a traversal from one face each successive face can be attached to the union of earlier faces along one shared edge, with its other vertices new. This follows by splitting the polygon on the shared diagonal; the vertices in the descendant subpolygon lie on the other side of that diagonal. Beginning with one even cycle and using the attachment construction realizes the whole block. Bridge blocks, isolated vertices and further block attachments are handled by Theorem~\ref{thm:dyadic-block-product}.
\end{proof}

The outerplanar conclusion by itself also follows from the theorem of Imrich, Lipovec, Peterin and \v{Z}igert that connected bipartite outerplanar graphs are partial cubes~\cite{ImrichLipovecPeterinZigert2007}, combined with the separated binary-coordinate realization in Theorem~\ref{thm:dyadic-universal-subdivision}. Here the even-cycle attachment works over any fixed induced dyadic core, not only an isometrically hypercubical graph. The sharp mixed short-path thresholds in Theorem~\ref{thm:dyadic-induced-theta-full} use the additional signed-power arithmetic of the integer distance graph. In particular the hub edge is essential to the unbounded length-three construction, but it introduces an independent sharp restriction on five-cycles through the same edge: at most four may have disjoint and mutually nonadjacent interiors, and if three triangles also meet the hubs with independent third vertices, none is possible.

\begin{theorem}[Induced subdivisions with prescribed lengths]\label{thm:dyadic-induced-subdivision-lengths}
Let $G$ be a finite simple graph, and replace each edge $e$ by an internally disjoint path of prescribed length $\ell_e\ge2$. Write $G_3$ for the spanning subgraph formed by the edges with $\ell_e=3$. If
\[
 |E(G_3[U])|\le3|U|\qquad(U\subseteq V(G)),
\]
then the resulting graph is induced dyadically embeddable. In particular, all prescribed lengths in $\{2\}\cup\{4,5,6,\ldots\}$ are allowed independently on an arbitrary graph, and all prescriptions $\ell_e\ge2$ are allowed on planar graphs and graphs of maximum degree at most six.
\end{theorem}
\begin{proof}
Use the induced dyadic factor on $\{-2,0,1,2,4\}$. Both $0$ and $2$ are adjacent to each other and to each of the three other positions $-2,1,4$, which are pairwise nonadjacent. Work in the Cartesian product of one such factor per original vertex, induced dyadic by Theorem~\ref{thm:dyadic-block-product}. Write $e_i$ for the unit vector at $i$, and choose hub $2e_i$ for original vertex $i$. Assign each length-three edge to one of its endpoints, with at most three assignments per endpoint. Such an assignment exists by Hall's theorem: on the left take the length-three edges, on the right take three copies of each vertex, and join an edge to the six copies of its endpoints. For any set of left vertices with endpoint union $U$, its size is at most $|E(G_3[U])|\le3|U|$, the size of its neighborhood. Assign a different port $t\in\{-2,1,4\}$ to each edge assigned to the same endpoint.

For a length-two edge $ij$ use the route
\[
 2e_i,\quad 2e_i+2e_j,\quad 2e_j.
\]
For a length-three edge $ij$ assigned to $i$ with port $t$ use
\[
 2e_i,\quad te_i,\quad te_i+2e_j,\quad 2e_j.
\]
These routes together with all the hubs induce exactly the desired short-path graph. The single-support vectors are hubs and their assigned ports; the ports in each factor are pairwise nonadjacent, and each port is adjacent to its own hub. Single-support vectors in different coordinates differ in two places. Two distinct double-support vectors have different supports, since there is only one edge per unordered pair in $G$; hence their coordinates differ in at least two places. A double-support vector is adjacent to a single-support vector precisely when the latter agrees with its nonzero digit on the single surviving coordinate. This gives just the specified incidences.

For each remaining edge $ij$, put $x=2e_i$, $y=2e_j$ and $z=2e_i+2e_j$. The base route $x,z,y$ is induced and $z$ is not a vertex of the short-path graph, by uniqueness of the support $\{i,j\}$. Give this edge its own private coordinate. For length four, use a private $K_2$ and the path
\[
 (x,0),\ (x,1),\ (z,1),\ (y,1),\ (y,0).
\]
For length five, use a private $K_3$ and the path
\[
 (x,0),\ (x,1),\ (z,1),\ (z,2),\ (y,2),\ (y,0).
\]
Both paths are induced by the Cartesian adjacency rule: $x,y$ differ in two coordinates, and in the second route the two copies of $z$ are consecutive. No new vertex with base coordinate $z$ is adjacent to an old vertex, since $z$ is absent from the short-path graph; a new vertex with base coordinate $x$ or $y$ can be adjacent among old vertices only to that very hub. For length at least six apply Lemma~\ref{lem:dyadic-induced-path-extension} to the base route of length two. Use separate private factors for all these additions. Every internal vertex has a nonzero coordinate in its own private factor and zeros in the others, excluding all cross-edges between the interiors of distinct long paths. The whole graph is an induced subgraph of the product host.
\end{proof}

The one-port special case (when $G_3$ is a pseudoforest) uses only a Cartesian product of triangles for the short-path construction, a Hamming graph. The general edge-label characterization of induced Hamming subgraphs is due to Klav\v{z}ar and Peterin \cite[Theorem~3.3]{KlavzarPeterin2005}. The three-port construction uses a noncomplete dyadic factor and explicit prescribed-length routes; it does not require preservation of graph distances. The planar and degree-six assertions follow because all their subgraphs have at most three times their order in edges.

\begin{theorem}[A finite obstruction to unrestricted induced subdivisions]\label{thm:dyadic-length-three-obstruction}
If replacing every edge of $K_n$ by a path of length three gives an induced dyadically embeddable graph, then $n\le2820$. Consequently, allowing arbitrary prescribed lengths at least two does not give a universal induced subdivision theorem. In contrast, all these subdivisions for $n\le7$ embed by Theorem~\ref{thm:dyadic-induced-subdivision-lengths}.
\end{theorem}
\begin{proof}
For an integer $a$ let $w(a)$ be the minimum number of signed powers of two (with nonnegative exponents) summing to $a$, and put $w(0)=0$. We use the classical signed-binary nonadjacent form \cite{Reitwiesner1960}: $a$ has a unique expansion in digits $0,\pm1$ with no adjacent nonzero digits, and its number of nonzero digits equals $w(a)$. For completeness, take a minimum-length sum, which has no repeated exponent since two terms at one exponent can be combined or canceled. Among these sums maximize the sum of the exponents. This maximum exists: for $t=w(a)>0$ and highest exponent $E$ the magnitude is at least $2^{E-t+1}$. Consecutive exponents with opposite signs could be combined into one term; consecutive exponents with equal signs can be replaced using $2^j+2^{j+1}=2^{j+2}-2^j$, increasing the exponent sum or allowing a further combination that decreases the length. Both contradict the choice. For uniqueness of nonadjacent expansions, at the least differing exponent the difference is either odd after scaling (impossible), or the two digits are opposite and their following digits both zero, which is also impossible modulo four after scaling. This proves the facts used below.

\emph{Covering a bounded-distance set.}
Write $P=\{0\}\cup\{\pm2^i:i\ge0\}$. Any finite nonempty integer set $A$ satisfying $w(a-b)\le3$ for all $a,b\in A$ is covered by at most $235$ translates of $P$. Translate by one member of $A$ so that all its members have nonadjacent weight at most three. Those of weight at most one already lie in $P$. If any other member exists, fix one, $z$, of weight two or three. Every member of weight at least two has some nonzero exponent within one of a nonzero exponent of $z$, for otherwise its difference from $z$ is itself in nonadjacent form, of weight at least four. There are at most nine possible exponents near the support of $z$ and two signs. Cover the remaining members by at most eighteen classes fixing one such signed digit. Subtract the fixed digit in each class. The new members have weight at most two and their pairwise differences still have weight at most three. Again the members of weight at most one are covered by $P$. If there are weight-two members, fix one of them; the same argument gives at most six nearby exponents, hence at most twelve classes fixing a signed digit. Subtracting it leaves weight one. Reversing the translations gives the claimed cover by at most $1+18(1+12)=235$ sets.

\emph{The port restriction.}
Suppose two hub labels are $c+a,c+b$, where $a=\epsilon2^p$, $b=\eta2^q$, $\epsilon,\eta\in\{-1,1\}$ and $q-p\ge4$. Every induced path of length three between them must use, at one of its hubs $c+u$ ($u=a$ or $b$), a first internal vertex at one of
\[
 c+u/2,\qquad c+2u,\qquad c-u
\]
(disregarding nonintegral positions). Indeed its increments sum to $b-a$. This difference has a unique two-term signed-power representation: for exponent gap at least three, the odd part of the absolute difference is $2^d-1$ or $2^d+1$ ($d\ge3$), each with a unique representation of the indicated difference or sum type, and no representation of the other type. This follows from binary expansion for sums and the least exponent for differences.

For a representation by three terms, if the least exponent occurs at least twice, combine two equal-sign terms or cancel opposite signs; cancellation would leave a single power, which is impossible. Three equal exponents are also impossible since the odd part would be one or three. Thus the combination of two terms leaves the unique two-term representation. If the least exponent occurs once, it equals $p$ by valuation. When this term is $-a$, the remaining two sum to $b$; when it is $a$, the remaining sum is $b-2a$, which has a unique two-term representation because the new gap is at least three. In all cases the three terms are obtained by splitting one of the two terms of the representation $b-a$ into two signed powers. The split terms cannot be consecutive on an induced path, since their sum is a signed power, giving a chord. Hence the order is split term, unsplit term, split term. Viewed from the hub corresponding to the split, the first move splits $-u$, and any splitting of $-u$ into two signed powers uses either two halves of $-u$ or the terms $u,-2u$. These yield exactly the three stated ports.

\emph{Counting hubs.}
In an induced embedding of the twice-subdivided clique, its $n$ hub labels form an independent set $A$, and $w(a-b)\le3$ since they are pairwise joined by a path of length three. Consider the hubs in one translate $c+P$ in the above cover. If $c$ is a hub, it is the only hub in this translate, since all other positions there are adjacent to it. Otherwise all hub offsets are signed powers with distinct exponents: opposite signs at the same exponent would give adjacent hubs. Suppose there are at least thirteen such hubs, and choose thirteen. When the distinct exponents are listed increasingly, any pair with index difference at least four has exponent gap at least four. There are at least
\[
 \binom{13}{2}-(12+11+10)=45
\]
such pairs. For each pair its required induced length-three path uses one of the three ports of one endpoint. The paths have pairwise disjoint internal vertices, so at most three pairs can be assigned to a given hub, and at most $39$ in total. This contradicts $45>39$. Thus each translate contains at most twelve hubs, and the cover implies $n\le235\cdot12=2820$. The assertion for $n\le7$ follows since every induced subgraph of $K_7$ has at most three times its order in edges.
\end{proof}

\begin{theorem}[Induced recognition in the cyclomatic number]\label{thm:dyadic-induced-feedback-edge-fpt}
Induced dyadic embeddability of a connected graph $G$ can be decided in time $2^{2^{O(k)}}\operatorname{poly}(|V(G)|)$, where $k=|E(G)|-|V(G)|+1$. For each 2-connected block of cycle rank $r\ge2$, one can find in polynomial time an equivalent induced subgraph on at most
\[
 (2r-1)5^{3(r-1)}-1
\]
vertices by retaining all branching vertices and selected full degree-two segments.
\end{theorem}
\begin{proof}
First suppose a graph $H$ of order $s\ge2$ is induced dyadically embeddable. By Theorem~\ref{thm:dyadic-finite-span} each component of order $c$ has an induced embedding in $[0,(4^{c-1}-1)/3]$. Set $P=4^s$ and translate the successive component embeddings by $3iP$, with $i=0,\ldots,t-1$ for the $t\le s$ components. For labels in different components the difference is $3(i-j)P+b$, with $|b|<P/2$. If $b\ne0$, it has the 2-adic valuation of $b$ and greater magnitude than $|b|$, so cannot be dyadic; if $b=0$, its nonzero odd factor is divisible by three. Thus the combined embedding is induced. All its labels lie in $[0,3s4^s)$, and $3s4^s<2^{4s}$ for $s\ge2$. Every endpoint difference therefore has at most $4s$ nonzero binary digits.

Every induced cycle embeds: for lengths three, four and five use respectively $(0,1,2)$, $(0,1,5,4)$ and $(0,1,3,7,8)$ in cyclic order; for lengths at least six start with one edge and add the remaining path by Lemma~\ref{lem:dyadic-induced-path-extension} with $d=1$. Bridges and singletons are immediate. By block closure it remains to handle a 2-connected noncycle block of rank $r\ge2$. As in Theorem~\ref{thm:dyadic-feedback-edge-fpt}, suppression of its degree-two segments gives $b\le2(r-1)$ branching vertices and $m\le3(r-1)$ segments between distinct branching vertices. In particular $b\ge2$.

Start with all $b$ branching vertices, initially without segments. While an unretained segment has length at most $4s+3$, where $s$ is the current retained order, keep the entire segment. Each addition gives new order at most $5s+2$, so the quantity $s+1$ increases by at most a factor of five. The process stops after at most $m$ additions with
\[
 s\le (b+1)5^m-1\le(2r-1)5^{3(r-1)}-1.
\]
The final subgraph $H$ is induced, since in particular every length-one segment is retained and all internal vertices of unretained segments are absent. Induced embeddability of the block therefore implies that of $H$. Conversely, take the bounded embedding of $H$ proved above. Each omitted segment has length at least $4s+4$, so Lemma~\ref{lem:dyadic-induced-path-extension} permits restoring all omitted paths simultaneously with their original lengths, with no unwanted adjacency. This proves equivalence. The finite induced recognition algorithm of Corollary~\ref{cor:dyadic-recognition}, applied separately to the retained components, takes $2^{O(s\log(s+1))}$ time; component placement and all kernel-retention operations have the stated bounds. Substituting the bound on $s$ and combining the blocks via Theorem~\ref{thm:dyadic-block-product} proves the claimed running time.
\end{proof}

\begin{theorem}[Fixed-parameter recognition by vertex-cover size]\label{thm:dyadic-vertex-cover-fpt}
Both unrestricted and induced dyadic embeddability can be decided in time $2^{O(t^2\log(t+2))}\operatorname{poly}(n)$, where $t$ is the minimum vertex-cover size of the input graph of order $n$. In the unrestricted case one can reduce to an equivalent subgraph of order at most $t+4\binom t2$, or certify nonembeddability directly. For induced recognition the bound is $t+3\binom t2$, refined to $t+2\binom t2+|E(G[C])|$ for a chosen vertex cover $C$ of size $t$, and to $t+2\bigl(\binom{t_A}2+\binom{t_B}2\bigr)$ for a bipartite graph when $C$ meets its two parts in sizes $t_A,t_B$.
\end{theorem}
\begin{proof}
Choose a vertex cover $C$ of size $t$. Its complement is independent. Delete from the complement all vertices of degree zero or one. This preserves and reflects embeddability, including induced embeddability by the block and component closure of Theorem~\ref{thm:dyadic-block-product}. Each remaining complement vertex has at least two neighbors in $C$ and therefore contributes to at least one pair-common-neighbor count in $C$.

In an unrestricted embedding any pair of vertices has at most four common neighbors, by Theorem~\ref{thm:dyadic-biclique-classification}. If the count of remaining complement vertices common to a pair exceeds four, reject. Otherwise summing these counts over the $\binom t2$ pairs bounds the remaining complement size by $4\binom t2$.

For induced embeddings the common neighbors drawn from the complement must be pairwise nonadjacent in $\mathcal D$. A pair at distance $3u$ has four common positions $-u,u,2u,4u$ after translation and reflection. The full graph on those positions is a four-vertex path, with independence number two. A pair at a dyadic distance has at most three common neighbors, and every other pair at most two. Thus no pair can have more than three independent common neighbors, and a nonadjacent pair has at most two by the displayed four-neighbor configuration (also Corollary~\ref{cor:dyadic-bip-local} for bipartite graphs). Reject a count exceeding the applicable bound for any pair. Otherwise summing over the pairs of $C$ bounds the complement size by $2\binom t2+|E(G[C])|\le3\binom t2$. In the bipartite case a pair in different parts has no common neighbor at all, so the smaller bound $2\bigl(\binom{t_A}2+\binom{t_B}2\bigr)$ follows. In both cases the reduced graph is equivalent because only isolated or degree-one vertices were deleted; no conditions on the retained nonedges have been dropped in the induced case.

Applying the appropriate finite recognition algorithm of Corollary~\ref{cor:dyadic-recognition} to each retained component yields the stated exponential dependence on $t$. If a cover is not given, branch on the two endpoints of any uncovered edge, including one of them and decreasing the remaining budget by one. Searching increasing budgets until a cover is found takes $2^{O(t)}\operatorname{poly}(n)$ time, absorbed in the bound. The case $t=0$ is immediate.
\end{proof}

Both the cycle-rank and vertex-cover reductions now handle ordinary and induced embeddings; the induced cycle-rank reduction uses private-coordinate paths to control nonedges. The prescribed-length subdivision theorem covers all planar base graphs; the twice-subdivided clique obstruction shows that its density hypothesis cannot be dropped without some replacement.

\section{Polynomial induced span for cacti of unrestricted cycle length}
\label{sec:weighted-cactus}

Charging the full length of a cycle whenever its block is selected can cost a logarithmic factor at each depth. Instead we split the two sides of a long cycle together, weighting each position by the branches attached there.

\begin{theorem}[Polynomial common hosts for bounded-degree cacti]\label{thm:weighted-cactus}
For $n,D\ge2$ put $h=\lceil(2D+1)\log_2 n\rceil+1$ and
$J=Q_4\square C_5\square K_3$. Every connected cactus of order at most $n$ and maximum degree at most $D$ is an induced subgraph of
\[
 J^{\square 3h}.
\]
For bipartite cacti the two noncube factors may be omitted, giving an induced embedding in $Q_{12h}$. For the full class the induced dyadic span is at most $64^{18h}$, and a single connected parity-template host of order at most $2\cdot64^{18h}=n^{O(D)}$ contains every such cactus inducedly. There is no restriction on cycle lengths.
\end{theorem}

\begin{proof}
\emph{Sites of a block.}
Use a single site for an edge, triangle, four-cycle or five-cycle. Within it use distinct values of a private coordinate graph $K_2,K_3,C_4$ or $C_5$, respectively, in their natural order. Realize $C_4$ in $Q_2$ in cyclic Gray order $00,01,11,10$. For longer cycles write the length as $2t+e$ with $e=4$ or $5$ and $t\ge1$. Use sites $0,\ldots,t$. In $C_e$ choose two vertices $a,b$ at distance two. At the first site use one closed $a,b$-arc, at the last the other, and at each intermediate site use just $a,b$. Join equal values at successive sites. These are precisely two paths of length $t$ joined by the two end arcs, as in Lemma~\ref{lem:dyadic-cycle-transitive-host}. Thus each site induces its private graph on the values present, and consecutive sites have exactly the equal-value edges between them. A private value present at two distinct sites occurs throughout the intervening interval. Every site has at most five vertices, and a site of a multisite block has at most four.

\emph{Regions and splits.}
Start with the entire graph as a fresh region. In a fresh region of order $m>1$ choose one block $B$ so that after deleting its edges each component $T_x$ at $x\in V(B)$ has order at most $\rho m$, where $\rho=1-1/(2D)$. Indeed use a weighted centroid of the vertex-block incidence tree as in Theorem~\ref{thm:dyadic-balanced-block-products}. A block centroid gives the bound $m/2$. At a vertex centroid choose the incident block in a largest branch, of weight $w$ between $(m-1)/D$ and $m/2$. The component at the centroid has size $m-w\le\rho m$, and all others have size at most $w$. Each $T_x$ contains $x$ and consists of whole remaining blocks.

On opening $B$ take its entire site interval. A site has weight $\sum_x |T_x|$ over its vertices. In the same step choose a weighted median site, so that both strict sides have at most half the interval weight. The children are the nonempty strict side intervals with their attached components, and the individual fresh regions $T_x$ at the median. On an interval child repeat the median split of that same block, without reopening it. On a fresh child start anew. Stop on single vertices, retaining them in subsequent partitions. Every descent to a side at least halves the size. A descent from the opening of a block to a fresh child, possibly through several interval steps, reduces size by a factor at most $\rho$. Thus on any branch the number of side steps is at most $\log_2 n$, and the number of steps entering fresh children is at most $\log n/(-\log\rho)\le2D\log n$. There are at most $h$ splitting levels.

\emph{Three colors suffice.}
For coloring only, join the two rail vertices at each strictly intermediate site of each multisite cycle. Each such site is now connected, and the end sites already induce paths. Consecutive sites are linked by the rail edges, so every interval together with its attached components is connected in the auxiliary graph. Fresh regions are connected as well.

Draw each cycle as a convex polygon in cyclic order. The endpoints of the added chords occur in opposite orders on the two rails when the polygon boundary is traversed. Hence the chords are nested and do not cross. Triangulate each remaining face, using the triangles as bags and joining triangles across shared diagonals. The bag graph is a tree, since cutting along a diagonal separates the polygon into two smaller polygons whose bag trees are joined by that diagonal. The triangles at each vertex form a connected fan. Use a single two-vertex bag for a bridge and link the block decompositions through singleton bags at cutvertices according to the incidence tree. A singleton graph needs just one bag.

At each level replace vertices in the bags by their region names, suppressing repetitions. The occurrence subtrees for vertices of a connected region have connected union, since the subtrees at the ends of each auxiliary edge meet in a bag. Thus these bags of size at most three form a tree decomposition of the simple region quotient. Color the root bag injectively and extend down the tree, preserving the colors on the parent intersection. By connectedness of occurrences this accounts for every previously colored vertex in the current bag. Three colors suffice, and in particular distinct regions joined by an original edge have different colors. The added chords are used only for this coloring.

\emph{Coordinates.}
Allocate one $J$ per level and color. Two bits of $Q_4$ are reserved for cuts and two for the private $Q_2$ (or one of its bits). Use the cyclic groups of orders five and three for the other private factors, and binary addition on bits. All translations preserve adjacency.

At the opening of a block record its private values in the slot of that region. At each median split in that block, including its opening, record the indicator of the strict left side and the indicator of the strict right side in the two cut bits of the current slot. Extend each indicator to the whole block by continuing its value at each end of the current interval constantly beyond that end. Explicitly, for the current interval $[l,r]$, median $p$ and any site index $j$ of the block, the two bits are
\[
 \bigl(\mathbf{1}_{l<p}\mathbf{1}_{j<p},\ \mathbf{1}_{p<r}\mathbf{1}_{j>p}\bigr).
\]
An empty side gives the identically zero bit. Thus each indicator changes at just one site boundary if its side is nonempty, and each boundary is cut exactly once. When the same slot is used several times in a block, add the contributions in the indicated groups. Denote the resulting local tuple on $B$ by $f_B$.

For each vertex $v$ of the whole graph let $p_B(v)$ be its attachment vertex on $B$, obtained by deleting the edges of $B$. Use the global tuple
\[
 f(v)=\sum_B f_B(p_B(v)).
\]
For vertices in one block, every other summand is constant there by the incidence tree. Hence a within-site edge changes only the private value by an edge, and an edge between sites changes only its unique cut bit. This proves preservation of all edges.

\emph{Prefixes and inducedness.}
A prefix through level $i$ includes all colors at levels up to and including $i$. Within a region at level $i$, differences at that level can occur only in its own color slot. To see this, connect two vertices inside the region by steps within sites or across consecutive sites, using the auxiliary graph restricted to the blocks of the region. In a fresh region all such blocks are unopened before this step. In an interval the only previously opened block used is its defining block, and all earlier cuts are constant on that interval. The current indicators from other intervals of the same block are constant here. The attachment formula therefore gives the assertion. It also shows that earlier prefixes are constant in a fresh region, and in an interval they vary only by the private value of the attachment on the defining block.

Vertices in distinct children of a split have distinct prefixes through that level. Different sides or a side and the median differ in the cut bits. Distinct median children differ in their private values, recorded either now or earlier. Inductively, equal prefixes through level $i$ imply membership in the same region at the start of level $i+1$. The converse can fail because vertices in one interval may already differ in the private value of its block. Eventual separation proves injectivity.

Suppose now two images are adjacent. At the first split separating their vertices $u,v$, say at level $i$, their prefixes must already differ, so their entire difference is one factor edge in that prefix. Opposite sides are impossible because their two cut bits differ. For distinct median children the two attachment vertices $x,y$ at the median must be adjacent in the private graph and hence in the original block. For a median child and a side, the private values must coincide. Take $x$ at the median and $y$ with that same value at the immediately neighboring site toward the side. Such a $y$ exists by persistence of the value along the interval. Again $xy$ is an actual edge. In both cases, orient the pair so that $u,x$ agree through level $i$ and $v,y$ agree through level $i$. The edge $xy$ has its only change in that prefix.

If $u\ne x$ or $v\ne y$, take the first later level $j$ at which either pair differs. Just before it each pair still lies in a common region by prefix separation. The two regions are distinct descendants of different children and are adjacent via $xy$, hence have different colors. Write $f_j$ for the projection to all slots at level $j$. Since $u,v$ agree there, as do $x,y$, we have
\[
 f_j(u)-f_j(x)=f_j(v)-f_j(y).
\]
The two differences are supported in disjoint color slots, so equality forces both to vanish, contrary to the choice of $j$. Therefore $u=x,v=y$, proving inducedness.

For bipartite cacti all private graphs fit in $Q_2$, leaving four bits per slot and thus $12h$ bits. For the full class use one base-$64$ digit for each binary coordinate and each cyclic factor, encoding $C_5$ by $0,1,3,7,8$ in cyclic order and $K_3$ by $0,1,2$. These digit maps are induced by direct subtraction. For a difference with highest changed place $k$ and at least one lower change, the lower sum $L$ is nonzero by radix uniqueness and satisfies
\[
 |L|\le 8(64^k-1)/63<64^k/2.
\]
The full difference has the same $2$-adic valuation as $L$ but larger absolute value, so cannot be a signed power of two. A single changed digit gives precisely the corresponding factor adjacencies. Padding unused slots by constants gives $18h$ digits and span at most $64^{18h}$. The one-leaf corona of the full dyadic graph on this interval gives the asserted connected common host with two parity templates, as in Corollary~\ref{cor:dyadic-cactus-common-host}.
\end{proof}

\subsection{An obstruction across moving row boundaries}
\label{sec:moving-mersenne}

Consider the squares $P_{2^k-1}\square P_{2^k-1}$ for $k\ge2$. The cases $k=2,3$ follow from Theorems~\ref{thm:dyadic-grid-oddparts} and~\ref{thm:dyadic-seven-grids}. We give a local restriction on any solution. Instead of one whole row at a time, consider groups one cell longer than a row, allowing the positions of the row boundaries within the groups to vary.

Let $M=2^k\ge8$ and $n=M-1$. Number the cells of the $n\times n$ grid in row-major order from zero. For $0\le r\le M-3$ let $S_r$ consist of the cells numbered $rM,\ldots,(r+1)M-1$. Since $n^2=(M-2)M+1$, only the final corner is left over. Fix an integer $c$. A group is \emph{aligned} if its label set is $c+qM+\{0,\ldots,M-1\}$ for some integer $q$, called its interval index. In zero-based row and column coordinates use the following path order on $S_r$:
\[
 v_r(j)=
 \begin{cases}
 (r+1,j),&0\le j\le r,\\
 (r,j-1),&r+1\le j<M .
 \end{cases}
\]
The two portions join vertically. For a labeling $f$ the offset permutation of an aligned group is $p_r(j)=f(v_r(j))-c-qM$.

\begin{theorem}[Rigidity of aligned transitions and the four-group obstruction]\label{thm:mersenne-moving}
In any injective dyadic labeling, two adjacent aligned groups $S_{s-1},S_s$ have consecutive interval indices and identical offset permutations. For increasing indices, a common permutation $p$ gives a dyadic labeling of their induced union if and only if its consecutive differences are dyadic in absolute value and
\[
 M+p(s+1)-p(s-1)
\]
is a power of two.

No four consecutive full groups can all be aligned. Equivalently, for every $2\le i\le M-4$ at least one of $S_{i-2},S_{i-1},S_i,S_{i+1}$ fails alignment. Thus at least $\lceil(M-5)/4\rceil=M/4-1$ groups fail alignment for each fixed $c$. All assertions hold also in column-major order by transposition.
\end{theorem}
\begin{proof}
The edges within each group are exactly its path edges. At transition $s$, $1\le s\le M-3$, the vertical edges join corresponding positions $j\ne s$. There is one more edge, horizontal in row $s$, from old position $s-1$ to new position $s+1$. This follows directly from the two row portions in the definition of $v_r$.

Suppose both groups are aligned. Their indices are distinct by injectivity. If the indices differed by at least two, all crossing edges would have length greater than $M$, hence divisible by $M$. The two neighbors of old position $s-1$ in the new group would have equal residues modulo $M$, which is impossible. Thus the indices are consecutive. Reflecting labels by $z\mapsto 2c+M-1-z$ negates the indices and complements each offset relative to $M-1$. We may therefore assume increasing indices.

Write $x_j,y_j$ for the old and new offsets. A crossing edge from offset $x$ to offset $y$ has length $M+y-x$ between $1$ and $2M-1$. Either $x=y$ or $x-y\ge M/2$. On the extra edge equality would force strict drops on both corresponding edges at positions $s-1,s+1$, putting the shared offset in opposite halves. Hence
\[
 x_{s-1}-y_{s+1}\ge M/2.
\]
The sum of the corresponding drops is
\[
 \sum_{j\ne s}(x_j-y_j)=y_s-x_s<M.
\]
If it vanishes, all corresponding offsets agree and the remaining offsets agree too. Otherwise exactly one position $j\ne s$ drops. Since the arrays are permutations, they exchange positions $s,j$ and agree elsewhere. Put $L=x_s=y_j$ and $H=x_j=y_s$, so $H-L\ge M/2$.

If $j=s-1$, the unchanged position $s+1$ has value $T$. The extra edge gives $H-T\ge M/2$. The old path gives dyadic difference $H-L$ and the new path gives dyadic difference $H-T$. Both must equal $M/2$, contradicting $L\ne T$. If $j=s+1$, the unchanged position $s-1$ has value $T$. The extra edge gives $T-L\ge M/2$. The old path gives dyadic difference $T-L$ and the new path gives dyadic difference $H-L$, again impossible.

In all other cases the unchanged offsets $U=x_{s-1}$ and $V=x_{s+1}$ are common dyadic neighbors of $L,H$ in $[0,M-1]$. Each lies strictly between $L$ and $H$. Indeed, an outside common neighbor would express $H-L$ as a difference of two positive powers of two at most $M/2$, which is too small. Thus
\[
 U-V<U-L\le M/2,
\]
contradicting the extra edge. This proves equality of the permutations even at the first and last transitions. For a common permutation the corresponding edges all have length $M$, so the path differences and the extra edge give exactly the stated criterion.

In any aligned run the consecutive index steps have the same sign, since reversing direction would repeat an index. After reflection if needed, four aligned groups beginning at $S_r$ would therefore have one common permutation $p$ satisfying
\[
 p(r)-p(r+2)\ge M/2,\qquad p(r+2)-p(r+4)\ge M/2
\]
by the first and third transitions. Their sum exceeds the maximum offset difference $M-1$. There are $M-5$ four-group windows and each failed group belongs to at most four. This gives the claimed count.
\end{proof}

\begin{proposition}[Local sharpness of the four-group obstruction]\label{prop:mersenne-three}
For every $M=2^k\ge8$ the subgraph induced by $S_0\cup S_1\cup S_2$ has a dyadic ordering with all three groups aligned in natural order.
\end{proposition}
\begin{proof}
Put $q=M/8$. For $a=0,\ldots,q-1$ form the list
\[
 q(6,4,2,0,1,3,5,7)+a,
\]
adding $a$ to each entry. Reverse the list for odd $a$ and concatenate in increasing order of $a$ to obtain $p$. Each residue modulo $q$ occurs with every quotient from zero to seven, so $p$ permutes $0,\ldots,M-1$. Within a list the absolute differences are $q$ or $2q$, and consecutive lists join with difference one by reversal.

Set $f(v_r(j))=rM+p(j)$ for $r=0,1,2$. The two extra edges have lengths
\[
 M+p(2)-p(0)=M+p(3)-p(1)=M-4q=M/2.
\]
Theorem~\ref{thm:mersenne-moving} applies to each adjacent pair, and there are no edges from $S_0$ to $S_2$ because the flattened index difference on a grid edge is at most $n$. This verifies every edge and uses the labels $0,\ldots,3M-1$ exactly once.
\end{proof}

Thus four is the shortest run length that always forces a failure of alignment from the induced subgraph alone. Corollary~\ref{cor:mersenne-nonextension} below rules out extending this triple to the whole square. For comparison, the direct labeling $(r,j)\mapsto Mr+j$ gives
\[
 n^2\le s_2(P_n\square P_n)\le (n-1)M+n=n^2+n-1 .
\]

\subsection{Extending aligned groups to the full square}
\label{sec:mersenne-extend}

The extra cells on either side of a pair of groups impose opposite conditions on one entry of the common permutation. These cells need not belong to aligned groups.

\begin{theorem}[Two exterior vertices exclude an aligned pair]\label{thm:mersenne-exterior-pair}
Retain the notation of Theorem~\ref{thm:mersenne-moving}. For $2\le s\le M-3$ the subgraph induced by
\[
 S_{s-1}\cup S_s\cup\{(s-1,s-2),(s+1,s+1)\}
\]
has no injective dyadic labeling in which both full groups are aligned at a common origin. Consequently, in any injective dyadic labeling of the entire square, only $S_0,S_1$ can possibly form an adjacent aligned pair. For each fixed origin at least
\[
 \boxed{\ M/2-2\ }
\]
of the $M-2$ full groups fail alignment. The conclusions hold also in column-major order.
\end{theorem}
\begin{proof}
Write $H=M/2$. We first record a constraint on two distinct offsets $a,b$ in $[0,M-1]$. A common dyadic neighbor $z$ outside $[0,2M-1]$ must lie below zero. Indeed, if $z\ge2M$, both distances exceed $M$, hence are multiples of $M$, impossible since $0<|a-b|<M$. If $a\ge H$ then $a-z>H$ and so $a-z\ge M$. The other distance cannot also be at least $M$, by the same divisibility argument. Thus $b-z\le H$. Since the difference of the distances is less than $M$, we obtain
\[
 a-z=M,\qquad b-z\le H,\qquad b\le a-H.
\]
By reflecting in the midpoint of $[0,2M-1]$, if $M+a,M+b$ have a common exterior neighbor and $a<H$, then $b\ge a+H$.

Suppose the two groups are aligned. By the two-group argument of Theorem~\ref{thm:mersenne-moving}, translate and, if necessary, reflect all labels so that the two groups use $[0,M-1]$ and $[M,2M-1]$ in that order with the same path permutation $p$. Put
\[
 A=p(s-1),\qquad B=p(s),\qquad C=p(s+1).
\]
The extra edge gives $A-C\ge H$. Each consecutive path difference is at most $H$.

The preceding vertex $(s-1,s-2)$ is adjacent to old positions $s-2$ and $s$. Its label is exterior by injectivity. If $B\ge H$, the first constraint gives $p(s-2)\le B-H$. The intermediate path value $A$ is a common dyadic neighbor of $p(s-2),B$ in $[0,M-1]$, so it lies strictly between them. Indeed, outside this interval the two distances would differ by at least $H$ although both are positive and at most $H$. It follows that $C\le A-H<B-H$, contradicting $|B-C|\le H$. Hence $B<H$.

The following vertex $(s+1,s+1)$ is adjacent to new positions $s$ and $s+2$. This is the leftover corner when $s=M-3$. Its label is also exterior, so the reflected constraint gives $p(s+2)\ge B+H$. Now $C$ lies strictly between $B$ and $p(s+2)$ by the same common-neighbor argument. Hence $A\ge C+H>B+H$, contradicting $|A-B|\le H$.

Finally the $M-3$ groups $S_1,\ldots,S_{M-3}$ have no two consecutive aligned members. At most $\lceil(M-3)/2\rceil= M/2-1$ are aligned there. Even allowing $S_0$, at most $M/2$ groups are aligned. Subtraction gives the bound, and transposition proves the column version.
\end{proof}

\begin{corollary}[Nonextendibility of three aligned groups]\label{cor:mersenne-nonextension}
No dyadic labeling of three consecutive aligned groups extends to an injective dyadic labeling of the whole square. In particular, the ordering in Proposition~\ref{prop:mersenne-three} cannot be extended even by the single cell $(3,3)$ with its incident edges to the three groups. If $S_0,S_1$ are not both aligned, at least $M/2-1$ full groups fail alignment.
\end{corollary}
\begin{proof}
For a triple starting at $S_r$, apply Theorem~\ref{thm:mersenne-exterior-pair} with $s=r+2$. The preceding vertex $(r+1,r)$ already belongs to $S_r$, so adding $(r+3,r+3)$ alone suffices for the contradiction. In the last assertion no adjacent pair is aligned, so at most half of the even number $M-2$ of groups can be aligned.
\end{proof}

The distinction between local and global alignment is essential. Proposition~\ref{prop:mersenne-three} supplies the first pair with the following exterior vertex present, since $(2,2)\in S_2$. The preceding vertex used in the proof does not exist for $s=1$.

\subsection{Exact extension criterion for the first pair}
\label{sec:first-pair-extension}

The exception in Theorem~\ref{thm:mersenne-exterior-pair} is genuine for injective dyadic labelings. We distinguish extension with arbitrary gaps from extension to a consecutive interval. Retain $M=2^k\ge8$, $n=M-1$ and write $q=M/8$, $H=M/2$.

\begin{theorem}[First-pair extension criterion]\label{thm:first-pair-extension}
Suppose $S_0,S_1$ have an aligned dyadic labeling of their induced union. Normalize by translation and reflection so their intervals are $[0,M-1]$ and $[M,2M-1]$, respectively. Write $p_j=p(j)$ for their common path permutation. The following conditions are equivalent.
\begin{enumerate}
\item The labeling extends injectively and dyadically to the cell $(2,2)$ with its edges to the pair.
\item For some integer $0\le d<2q$,
\[
 (p_0,p_1,p_2,p_3)=(d+6q,d+4q,d+2q,d).
\]
\item The labeling extends injectively and dyadically to the entire square with span at most $n^2+n$.
\end{enumerate}
The normalized label of $(2,2)$ is forced to be $2M+d$.
\end{theorem}
\begin{proof}
Set $(A,B,C,D)=(p_0,p_1,p_2,p_3)$. The extra edge of the first transition gives $A-C\ge H$ and $M-(A-C)$ dyadic. Since $B$ is adjacent in path order to both $A,C$, it lies strictly between them. Otherwise the two positive distances, each at most $H$, would differ by at least $H$. Put $\alpha=A-C$ and $v=B-C$. The three powers of two $A-B,v,M-\alpha$ sum to $M$. The largest must equal $H$ since three terms at most $H/2$ cannot suffice, and the remaining two must each equal $H/2$. Thus $\alpha=H$ or $3H/2$, with $v=H/2$ in the first case.

Write the label of $(2,2)$ as $M+Z$. It is adjacent to $M+B,M+D$ and outside the occupied intervals. It cannot be negative, since then both distances would exceed $M$ and be divisible by $M$. Hence $Z\ge M$.

Suppose $D>C$ and put $w=D-C$. The equality
\[
 Z-C=v+(Z-B)=w+(Z-D)
\]
gives two representations as sums of two powers of two. Binary expansion determines the unordered summands uniquely, also for equal summands. Since $v\ne w$, it follows that $Z-C=v+w>\alpha$. If $\alpha=H$, this forces $w=H$ and $D=A$. If $\alpha=3H/2$, the distinct powers $v,w\le H$ have sum at most $3H/2$. Both are impossible.

Thus $D<C<H$. Now $Z-D>H$ and $Z-B<Z-D$ are powers whose difference is $B-D<M$. The larger of two distinct powers of two is at most twice their difference, so $H<Z-D\le 2(B-D)<2M$. Hence $Z-D=M$ and $Z-B\le H$. Write $u=C-D$, a power of two. We have $v+u=B-D\ge H$. If $\alpha=3H/2$, then $u\le C<H/2$, forcing $v=H$. But $Z-B=H-u$ is strictly between $H/2$ and $H$. Hence $\alpha=H$, $v=H/2$ and $H/2\le u\le C<H$, giving $u=H/2$. Setting $d=D$ yields the required pattern and $M+Z=2M+d$. The bound $d<2q$ follows from $A<M$.

Conversely, given the pattern, the following array extends the original pair. The column index is $j$ and the row index is $i$.
\[
\begin{array}{c|ccc}
 & j=0 & j=1 & 2\le j\le M-2\\ \hline
 i=0 & p_1 & p_2 & p_{j+1}\\
 i=1 & p_0 & M+p_2 & M+p_{j+1}\\
 2\le i\le M-2 & (i-1)M+p_0 & (i-1)M+p_1 & iM+p_{j+1}
\end{array}
\]
In rows $i\ge2$ the first horizontal difference is $2q$ and the next is $M+p_3-p_1=H$. All remaining horizontal differences there are consecutive path differences. From row one to row two every vertical difference is $M$ except at column one, where it is $2q$. Subsequent rows are translates by $M$. The first two rows already have their required edges. In zero-based coordinates the original pair fixes these two rows and the cells $(2,0),(2,1)$, whose labels in the array are $M+p_0,M+p_1$.

The first two full intervals are occupied precisely by $S_0,S_1$. In each interval of index $2$ through $M-3$ the suffix of one row uses $p_3,\ldots,p_{M-1}$ and the following row contributes $p_0,p_1$. Thus each intermediate interval omits only $p_2$. The final interval of index $M-2$ uses just the suffix and omits exactly $p_0,p_1,p_2$. The containing interval has $(M-4)+3=n$ unused positions. Thus all labels are distinct and lie in $[0,(M-1)M-1]$, of size $n^2+n$. Restriction proves the remaining implication.
\end{proof}

The first two groups in Proposition~\ref{prop:mersenne-three} satisfy the criterion with $d=0$ for every $k$. Hence the first pair extends to the entire square if gaps are allowed, although that proposition's prescribed third group cannot be retained.

\begin{proposition}[Exact span with an aligned first pair at side seven]\label{prop:first-pair-seven}
Among injective dyadic labelings of $P_7\square P_7$ with $S_0,S_1$ aligned at a common origin, the minimum span is $51$.
\end{proposition}
\begin{proof}
An upper witness, omitting just $26$ and $49$ in $[0,50]$, is
\[
\begin{pmatrix}
4&2&0&1&5&7&3\\
6&10&8&9&13&15&11\\
14&12&16&17&21&19&27\\
30&28&20&18&22&23&31\\
46&44&36&34&38&39&35\\
50&48&32&33&37&41&43\\
42&40&24&25&29&45&47
\end{pmatrix}.
\]
For the lower bound we use the exhaustive check in \texttt{anc/mersenne489/exact.py}. Any labeling of span at most $50$ translates into $[0,49]$. Reflecting within that interval if needed, the two groups occupy consecutive increasing intervals starting at $a$ and $a+8$, $0\le a\le34$, by Theorem~\ref{thm:mersenne-moving}. Enumerating permutations of $0,\ldots,7$ with dyadic path differences and dyadic $8+p_2-p_0$ gives $65$ possibilities. The verifier tests all $35\cdot65=2275$ initial assignments without relying on the new extension criterion.

Each remaining vertex starts with the $34$ unused labels. Delete labels fixed elsewhere and values having no compatible value in a neighboring domain, repeating to stability. Reject empty domains, repeated singleton assignments, and a union of remaining domains smaller than $33$. These tests preserve every solution. At stability branch on every value of a smallest nonsingleton domain. This is exhaustive by induction on total domain size. The search rejects all initial assignments in $14{,}453$ recursive calls. The same program checks all $84$ edges and injectivity of the displayed witness.

An independent certificate in \texttt{anc/mersenne490/branches.bin} records the exclusion using only assignments to individual cells. The checker \texttt{check.py} in that directory enumerates both initial groups directly in flattened order, without assuming equality of their permutations. It recovers $65$ assignments before translation. For each translated root it reads a preorder tree with one byte per node specifying an unassigned cell. It recursively checks a child for every unused label in $[0,49]$ compatible with the already assigned neighbors of that cell, in increasing label order. A branch closes only when there is no such label. Any completion would follow one of these children at every step until no unassigned cell remained, which the checker rejects. The checker also rejects missing or trailing data. The $2{,}275$ trees contain $122{,}186$ nodes and $34{,}002$ empty-domain leaves.
\end{proof}

The unrestricted span at side seven is $49$ by Theorem~\ref{thm:dyadic-seven-grids}. Thus the first pair costs exactly two additional positions there. 

\begin{theorem}[Realization of every first-pair parameter and exact construction span]\label{thm:first-pair-all-d}
For every $k\ge3$ and every integer $0\le d<2q$ there exists an aligned first pair satisfying Theorem~\ref{thm:first-pair-extension} with parameter $d$. For every such pair, the particular extension array in that theorem has span
\[
 \boxed{\displaystyle n^2+n-\mathbf{1}_{\{d=2q-1\}}.}
\]
In particular an aligned first pair can be retained with span $n^2+n-1$ for every $k\ge3$.
\end{theorem}
\begin{proof}
Write $d=e q+r$ with $e\in\{0,1\}$ and $0\le r<q$. Use the quotient paths
\[
 P_0=(6,4,2,0,1,3,5,7),\qquad
 P_1=(7,5,3,1,0,2,4,6).
\]
Both permute $0,\ldots,7$ with consecutive absolute differences one or two. Let $\oplus$ denote bitwise exclusive or and set
\[
 r_i=r\oplus i\oplus\lfloor i/2\rfloor,\qquad 0\le i<q.
\]
These values permute $0,\ldots,q-1$ and begin at $r$. Indeed $q$ is a power of two, and the binary Gray transform $i\mapsto i\oplus\lfloor i/2\rfloor$ is invertible by recovering the bits from highest to lowest. On incrementing $i$, the trailing ones and the next zero change, so only the highest changed bit survives in the difference by exclusive or of the two Gray words. Translation by exclusive or with $r$ preserves this single-bit change. Thus successive absolute differences are powers of two. For $q=1$ the list consists of zero alone.

Concatenate the lists $qP_e+r_i$ in increasing order of $i$, adding $r_i$ entrywise and reversing each odd-indexed list. Each residue modulo $q$ occurs with every quotient. Consecutive differences within each list have magnitude $q$ or $2q$, and the reversal keeps the quotient fixed at each join. Hence the resulting permutation $p$ has dyadic path differences. Its first four entries are $d+6q,d+4q,d+2q,d$, and the extra crossing length is $M+p_2-p_0=M/2$. Theorem~\ref{thm:mersenne-moving} therefore gives an aligned first pair, which extends by Theorem~\ref{thm:first-pair-extension}.

For any admissible pair with this parameter, the final interval of the array omits precisely $p_0,p_1,p_2$. The top offset $M-1$ is omitted exactly when $p_0=M-1$, equivalently $d=2q-1$. In that case $M-2$ is present, since the next largest omitted offset is $M-1-2q$. The first interval contains zero, proving the stated span.
\end{proof}

This formula measures the displayed construction. At side seven its best span is $55$, whereas Proposition~\ref{prop:first-pair-seven} gives the optimum $51$ with the first pair aligned.

\subsection{Shortening the last rows at width fifteen}
\label{sec:shorten-fifteen}

Consider the array of Theorem~\ref{thm:first-pair-extension} with $M=16$ and width $15$. We allow a variable number of rows by continuing or stopping the translation rule. For an admissible permutation $p$ the rows, numbered from zero, are
\[
 R_0=(p_1,\ldots,p_{15}),\qquad R_1=(p_0,16+p_2,\ldots,16+p_{15}),
\]
\[
 R_i=16i+(p_0-16,p_1-16,p_3,\ldots,p_{15})\qquad(i\ge2),
\]
where addition to a row is entrywise. Admissibility here means a permutation of $0,\ldots,15$ with dyadic consecutive absolute differences and prefix $(d+12,d+8,d+4,d)$ for $0\le d\le3$.

\begin{theorem}[Three replacement rows at width fifteen]\label{thm:shorten-fifteen}
For every $m\ge6$, the grid $P_m\square P_{15}$ has a dyadic embedding of span $16m-6$ with the first two groups aligned. In particular the $15\times15$ square admits such an embedding of span $234$. More generally, for powers of two $U,V\ge1$,
\[
 s_2(P_{Um}\square P_{15V})\le UV(16m-6).
\]
\end{theorem}
\begin{proof}
Use
\[
 p=(12,8,4,0,1,2,6,10,11,3,5,7,15,14,13,9).
\]
Keep rows $R_0,\ldots,R_{m-4}$. Put $b=16(m-4)$ and append the following three rows, adding $b$ to every entry:
\[
\setlength{\arraycolsep}{2.3pt}
\left(\begin{array}{*{15}{c}}
4&8&16&17&18&22&26&27&19&21&23&31&30&29&25\\
20&24&32&33&34&38&42&43&51&53&55&47&46&45&41\\
12&28&36&37&35&39&40&44&52&54&56&48&50&49&57
\end{array}\right).
\]
Since $m-4\ge2$, the first two groups survive intact. In zero-based row-major order, positions $0$ through $15$ comprise row zero and cell $(1,0)$, while positions $16$ through $31$ comprise the rest of row one and cells $(2,0),(2,1)$. Their label sets are $[0,15]$ and $[16,31]$, respectively. Its edges satisfy the same path and translation checks as in Theorem~\ref{thm:first-pair-extension}. The last retained row relative to $b$ is
\[
 (-4,-8,0,1,2,6,10,11,3,5,7,15,14,13,9).
\]
The joining differences are eight followed by fourteen sixteens. Between the next two rows the differences are sixteen or thirty-two. The final vertical differences in order are
\[
 (8,4,4,4,1,1,2,1,1,1,1,1,4,4,16).
\]
The horizontal differences of the three displayed rows are all in $\{1,2,4,8,16\}$.

The retained labels in $[b,b+15]$ omit precisely $b+4,b+8,b+12$. The new rows use these three labels and each integer in $[b+16,b+57]$ exactly once. The only holes from zero through $b+57$ are $16i+4$ for $2\le i<m-4$, giving $m-6$ holes and span $15m+(m-6)$. At $m=6$ there are no holes. Finally apply the reflected block formula of Theorem~\ref{thm:dyadic-grid-folding}, replacing each used label $x$ by its block $UVx+[0,UV-1]$. Distinct blocks are disjoint even with missing labels. The edge calculation is unchanged and the span is multiplied by $UV$.
\end{proof}

\begin{proposition}[Exact costs with one, two or three free rows]\label{prop:shorten-fifteen-exact}
For $h=1,2,3$ let $L_h$ be the minimum span on the $15\times15$ square when rows $0$ through $14-h$ are $R_i$ for some admissible $p$ and the last $h$ rows are arbitrary. Then
\[
 \boxed{L_1=239,\qquad L_2=236,\qquad L_3=234.}
\]
\end{proposition}
\begin{proof}
For $h=1$ keep the entire array with $d=3$ as in Theorem~\ref{thm:first-pair-all-d}. For $h=3$ use Theorem~\ref{thm:shorten-fifteen}. For $h=2$ take
\[
 p=(13,9,5,1,0,2,10,12,14,6,7,8,4,3,11,15).
\]
After $R_{12}$ append these two rows with $192$ added entrywise:
\[
\setlength{\arraycolsep}{2.3pt}
\left(\begin{array}{*{15}{c}}
13&9&17&16&18&26&28&30&38&39&40&36&35&27&19\\
29&25&21&20&22&24&32&34&42&43&41&37&33&31&23
\end{array}\right).
\]
The absolute vertical differences from $R_{12}$ to the first new row are eight copies of $16$, five copies of $32$, then $16,4$. Between the two new rows they are
\[
 (16,16,4,4,4,2,4,4,4,2,1,1,2,4,4).
\]
Horizontal differences are dyadic by subtraction. The thirty offsets relative to $192$ exhaust $\{9,13\}\cup[16,43]$ without repetition. The retained rows omit offsets $5,9,13$ in the last block, so no label is repeated and offset $5$ remains unused. The maximum is $235$ and the minimum is zero.

For the lower bounds use the exhaustive verifier \texttt{anc/mersenne491/check.cpp}. Set $b=16(14-h)$ and take the candidate span bound $T=238,235,233$, respectively. The fixed rows contain zero and reach at least $b+14$, since their last interval omits only $p_0,p_1,p_2$ and at most one of these is in $\{14,15\}$. Every new label must therefore lie in $[b+15-T,T-1]$, including possible negative labels. Within this interval the available labels are exactly the negative integers, the values $16i+p_2$ for $2\le i\le14-h$, the two labels $b+p_0,b+p_1$, and all integers above $b+15$.

The following counts include both endpoints of the candidate interval $[a,z]$ and count available labels before any free cell is filled.
\[
\begin{array}{c|rr|rr|rr}
h&b&T&a&z&z-a+1&\text{available}\\ \hline
1&208&238&-15&237&253&43\\
2&192&235&-28&234&263&68\\
3&176&233&-42&232&275&95
\end{array}
\]
Thus at most $95$ bits are needed in the unsigned $128$-bit mask. Subtracting $a$ gives indices from zero to at most $274$ in the $320$-entry adjacency table, and $15h\le45$ bounds the storage for free cells.

The program extends each prescribed prefix by every unused offset at dyadic distance from its predecessor. This yields respectively $12{,}945$, $10{,}132$, $11{,}146$ and $21{,}138$ permutations for $d=0,1,2,3$. For each it fills the free rectangle by columns from left to right, top to bottom within each column. It branches over every unused available label at dyadic distance from the upper neighbor and, where present, the left neighbor, rejecting a branch if its current span exceeds $T$. These are necessary constraints and all edges are checked by the time their later endpoint is assigned. No branch completes for any of the three bounds. The explicit upper witnesses are checked separately by \texttt{witness.py}.

An independent search in \texttt{anc/mersenne492/reverse.cpp} constructs the fixed label set explicitly, starts from $[1-T,T-1]$ since zero is fixed, and fills columns from right to left without bit masks. It also finds no completion at any of the three bounds. The two searches visit $1{,}048{,}602{,}645$ and $1{,}324{,}053{,}327$ nodes, respectively, over all three bounds. The archived logs summarize the searches. Reproduction of the exclusions requires running the programs. A separate subset dynamic program in \texttt{counts.py} confirms the four permutation counts.
\end{proof}

These lower bounds depend on the retained rows. The next construction changes both ends of the array.

\subsection{Changing both ends at width fifteen}
\label{sec:both-fifteen}

\begin{theorem}[A seven-row ordering with a repeatable middle row]\label{thm:both-fifteen}
For $m\ge7$ and powers of two $U,V\ge1$,
\[
 s_2(P_{Um}\square P_{15V})\le UV(16m-7).
\]
Equality holds for $m=7$. In particular $P_7\square P_{15}$ has a dyadic ordering, and
\[
 225\le s_2(P_{15}\square P_{15})\le233.
\]
\end{theorem}
\begin{proof}
Start with the following seven rows, denoted in order by $A_1,A_2,A_3,B,C_1,C_2,C_3$.
\[
\setlength{\arraycolsep}{2pt}
\left(\begin{array}{*{15}{r}}
11&19&3&1&0&32&33&34&2&6&4&36&38&37&5\\
27&23&7&9&8&40&41&42&10&14&12&44&46&45&13\\
35&31&15&17&16&24&25&26&18&22&20&28&30&29&21\\
43&39&47&49&48&56&57&58&50&54&52&60&62&61&53\\
51&55&63&65&64&72&73&74&66&70&68&76&78&77&69\\
67&71&79&81&80&88&89&90&98&102&100&92&94&93&85\\
59&75&83&82&84&86&87&91&99&103&104&96&95&97&101
\end{array}\right).
\]
Direct subtraction gives only $1,2,4,8,16,32$ as absolute edge differences. In particular the join above $B$ has two eights followed by thirteen thirty-twos, and the join below has one eight followed by fourteen sixteens.

Put $q=m-7$. Keep the three $A$ rows, replace $B$ by $B+16j$ in order for $0\le j\le q$, and translate all three $C$ rows by $16q$. Every old type of edge retains its difference and the new vertical edges have difference $16$. In the order $1,2,4,8,16,32$, the edge counts are
\[
 (33,23,22,48,38,24)+q(4,3,2,5,15,0).
\]
Indeed each extra copy contributes the fourteen horizontal edges of $B$ and fifteen vertical edges. The total is $188+29q=29m-15$.

For injectivity, the $A$ rows fill $[0,46]\setminus\{39,43\}$. The first two entries of $B$ supply these missing labels. In block $I_j=47+16j+[0,15]$, the last thirteen entries of $B+16j$ omit just offsets $4,8,12$. When $j<q$, the first two entries of the next row supply offsets $12,8$. In $I_q$ the translated $C$ rows supply all three missing offsets and their remaining entries fill $[63+16q,104+16q]$. Thus the only holes are
\[
 51+16j\qquad(0\le j<q).
\]
This gives span $105+16q=16m-7$. Use the reflected formula in the proof of Theorem~\ref{thm:dyadic-grid-folding}. Even with gaps, the blocks $UVx+[0,UV-1]$ for distinct used labels $x$ are disjoint. Internal differences are $1$ or $U$, and reflection makes the local offsets agree across block boundaries, multiplying each original difference by $UV$. Both extreme blocks are full, so the span is multiplied by $UV$ as well. At $m=7$ the bound equals the number of vertices, proving equality. The program \texttt{anc/mersenne493/verify.py} checks heights $7$ through $71$. The independent \texttt{anc/mersenne494/edges.py} also checks the census at heights $72,107,1007$ and verifies all $96$ folds with $m\in\{7,8,9,15,71,72\}$ and $U,V\in\{1,2,4,8\}$.
\end{proof}

\begin{proposition}[Four free rows]\label{prop:four-fifteen}
Extending the definition in Proposition~\ref{prop:shorten-fifteen-exact} to $h=4$ gives $L_4=234$.
\end{proposition}
\begin{proof}
The three-row construction gives the upper bound. Suppose the span is at most $233$. The fixed rows $R_0,\ldots,R_{10}$ contain zero. The last block omits offsets $4+d,8+d,12+d$, so the fixed maximum is $175$ for $d=0,1,2$ and $174$ for $d=3$. Thus every label lies in $[-58,232]$. By the row formula the available labels are precisely
\[
 [-58,-1]\cup\{16i+4+d:2\le i\le10\}
 \cup\{168+d,172+d\}\cup[176,232].
\]
There are $58+9+2+57=126$ candidates, independent of the suffix of $p$. The last fixed row begins with $156+d,152+d,160+d$ and continues with $160+p_4,\ldots,160+p_{15}$.

The exhaustive check in \texttt{anc/mersenne493/four.cpp} generates this suffix while filling the four free rows, one column at a time. For unused offsets $S$ and preceding offset $z$, a completion exists if $S$ is empty or some $w\in S$ at dyadic distance from $z$ admits a completion from $w$ with $S\setminus\{w\}$. This recursion is exact by deleting the first step. The program caches its values and tries every permitted next offset with a completable suffix.

Within each column it tries every remaining candidate at dyadic distance from the upper and, when present, left neighbors. After choosing $x$ it deletes $x$ and every $y$ with $|x-y|\ge233$. This removes no feasible solution. The initial range may admit extra labels when the fixed maximum is $175$, which only enlarges the search. Candidate sets fit in $128$ bits and adding $60$ to a label gives an index between $2$ and $292$ in the $300$-entry tables. For $d=0,1,2,3$ respectively, the numbers of calls to the column search are
\[
 354{,}247{,}083,\quad354{,}084{,}266,\quad
 412{,}862{,}653,\quad674{,}789{,}943.
\]
None completes the last column. Since every feasible labeling would follow a branch to completion, the lower bound follows.

The independent program \texttt{anc/mersenne494/audit.cpp} generates all $55{,}361$ admissible permutations, constructs the fixed rows explicitly and stores the boundary sequences in a prefix tree. It tracks the actual extrema and confirms the exclusion. For $d=2$ it visits $412{,}862{,}595$ nodes, $58$ fewer because the exact maximum excludes $-58$. Initializing the maximum to $174$ instead recovers the original count. The other three counts agree directly. As a positive control, allowing span $234$ yields a verified completion for $d=0$. The archived logs summarize the searches. Instructions for reproducing them appear in \texttt{V494\_README.txt}.
\end{proof}

The first row of Theorem~\ref{thm:both-fifteen} already spans $39$ integers, so the construction leaves the prescribed initial family. The four-row obstruction does not exclude a dyadic ordering with a different initial region. For the square the eight remaining holes in this construction run from $51$ to $163$ in steps of $16$.

\renewcommand{\partroadmap}{%
\label{nav:part:extremal}
  \begin{minipage}{0.83\textwidth}
  \centering
  {\small\sffamily\bfseries\color{CoverTeal} Chapters in this part\par}
  \vspace{8pt}
  \renewcommand{\arraystretch}{1.02}
  \begin{tabular}{@{}>{\color{CoverTeal}\bfseries}r p{0.70\textwidth}@{}}
\ref{nav:chap:smooth-extremal} & \hyperref[nav:chap:smooth-extremal]{Smooth-difference extremal constructions} \\[3pt]
\ref{nav:chap:dense-extremal} & \hyperref[nav:chap:dense-extremal]{Extremal densities of uniformly prime graphs} \\[3pt]
\ref{nav:chap:template-extremal} & \hyperref[nav:chap:template-extremal]{Extremal theory with template constraints} \\[3pt]
  \end{tabular}
  \end{minipage}}
\part{Extremal theory}

\chapter{Smooth-difference extremal constructions}\label{nav:chap:smooth-extremal}

\section{A three-prime construction and an extremal lower bound}\label{nav:sec:three-prime}
\label{sec:three-prime-extremal}

\begin{definition}[Extremal functions for uniform primality]\label{def:extremal-functions}
For $N\ge1$, write $\operatorname{ex}_{\rm UP}(N)$ for the maximum number of edges in a uniformly prime graph of order $N$. Write $\operatorname{ex}_{\rm UP}^{\rm conn}(N)$ for the corresponding maximum over connected uniformly prime graphs. The connected family is nonempty because $P_N$ is uniformly prime.
\end{definition}

\begin{definition}[Three-prime distance graph]\label{def:three-prime-distance}
For a positive integer $n$, let $\mathcal H_n$ be the graph on
$\{0,\ldots,n-1\}$ in which distinct indices are adjacent precisely when
their difference has no prime divisor outside $\{2,3,5\}$.  Write
\[
\mathcal D_3(n)=\{2^r3^s5^t<n:r,s,t\geq0\}.
\]
\end{definition}

\begin{lemma}\label{lem:thirty-block-capacities}
For every integer $a$, let $c_1<\cdots<c_8$ be the eight elements of
$\{a,\ldots,a+29\}$ relatively prime to $30$.  The other $22$ elements
can be partitioned into sets $L_1,\ldots,L_8$ such that
\[
|L_j|=3\quad(1\leq j\leq6),\qquad
|L_7|=|L_8|=2,
\]
and $\gcd(c_j,\ell)=1$ for every $\ell\in L_j$.
Moreover, $\gcd(c_j,c_{j+1})=1$ for $1\leq j<8$.
\end{lemma}

\begin{proof}
The assertions depend only on $a\bmod30$.  For each of the $30$
residue classes, form a bipartite graph between the $22$ noncenter
offsets and eight center slots, with capacities
$(3,3,3,3,3,3,2,2)$.  Join offset $u$ to center offset $v$ when
$|u-v|$ is a positive integer with no prime divisor outside
$\{2,3,5\}$.  A finite exact augmenting-path calculation finds a
matching saturating all $22$ noncenter offsets for every residue
class.  The same calculation checks that each successive pair of
center offsets has a difference with no prime divisor outside
$\{2,3,5\}$.  Since the center labels are coprime to $30$, these
conditions imply the required gcd equalities.  A standalone Python
certificate implementing all $30$ cases accompanies the manuscript.
\end{proof}

\begin{theorem}\label{thm:three-prime-extremal}
For every $n\geq2$ there is a connected uniformly prime graph $F_n$
with $30n$ vertices and
\[
|E(F_n)|=29n+
8\sum_{d\in\mathcal D_3(n)}(n-d).
\]
\end{theorem}

\begin{proof}
Take eight disjoint copies of $\mathcal H_n$, with vertices
$v_{i,j}$ for $0\leq i<n$ and $1\leq j\leq8$.  For each $i$ join
$v_{i,j}$ to $v_{i,j+1}$ for $1\leq j<8$.  Attach three leaves to
each $v_{i,j}$ with $j\leq6$, and two leaves to each of $v_{i,7}$
and $v_{i,8}$.  The graph has $30n$ vertices.

Fix any positive starting label $a$ and split the labeling interval
into the blocks $\{a+30i,\ldots,a+30i+29\}$.
In block $i$, assign the eight labels relatively prime to $30$,
in increasing order, to $v_{i,1},\ldots,v_{i,8}$.
The center offset of each layer $j$ is independent of $i$.
Consequently, for an edge in the $j$th copy of $\mathcal H_n$,
the difference between its labels equals $30d$ for some
$d\in\mathcal D_3(n)$.  All its prime factors belong to
$\{2,3,5\}$, whereas both center labels are coprime to $30$.
The labels are therefore coprime.

The edges between successive centers in each block are coprime
by Lemma~\ref{lem:thirty-block-capacities}.  Apply the same lemma
in every block to distribute the remaining $22$ labels to the
prescribed leaves.  This gives a prime labeling for every $a$.
The graph is connected because each $\mathcal H_n$ contains the
path of successive indices and the eight copies are joined within
each block.

Each copy of $\mathcal H_n$ has
$\sum_{d\in\mathcal D_3(n)}(n-d)$ edges.  There are eight copies,
$7n$ joining edges, and $22n$ pendant edges, yielding the formula.
\end{proof}

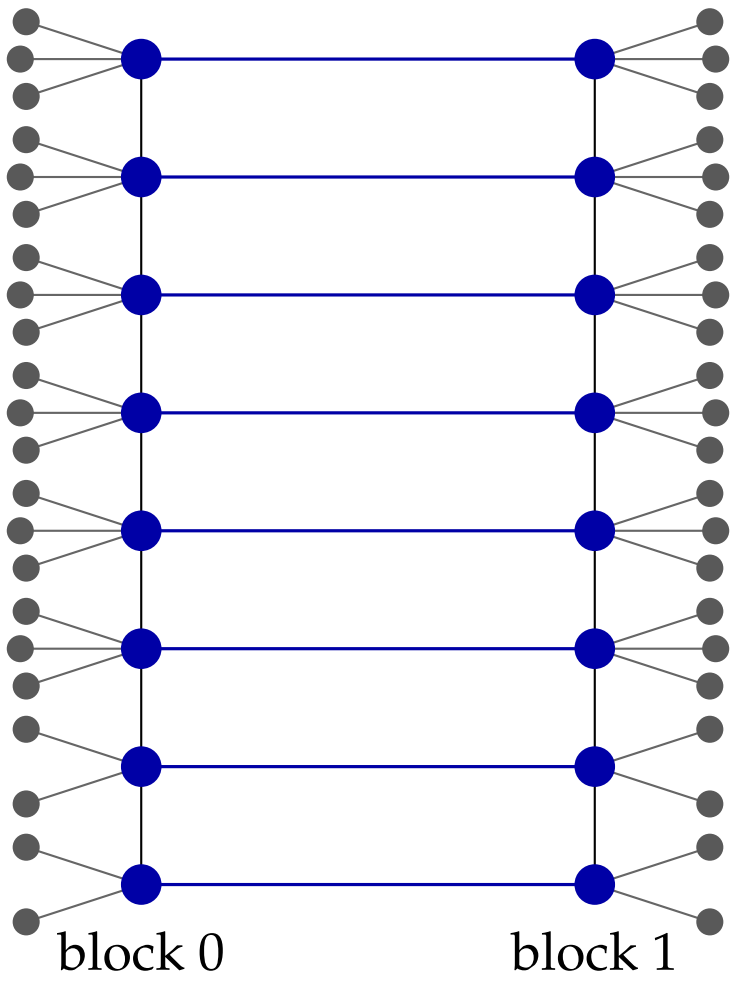
\begin{figure}[!htbp]
\centering
\begin{tikzpicture}[x=1cm,y=1cm,font=\small,dot/.style={circle,fill=black,inner sep=2pt},core/.style={circle,fill=blue!65!black,inner sep=2.7pt},leaf/.style={circle,fill=black!65,inner sep=1.8pt},term/.style={circle,fill=teal!70!black,inner sep=2.8pt},num/.style={circle,draw,fill=white,inner sep=1.5pt,minimum size=5.5mm},numblue/.style={num,draw=blue!70!black,fill=blue!9},numred/.style={num,draw=red!65!black,fill=red!8},boxnode/.style={rectangle,rounded corners=2pt,draw,fill=white,inner sep=3pt},blue/.style={blue!65!black,semithick},light/.style={black!60},red/.style={red!65!black,semithick}]
\coordinate (c00) at (0.000,3.100);
\coordinate (l000) at (-0.761,3.347);
\coordinate (l001) at (-0.800,3.100);
\coordinate (l002) at (-0.761,2.853);
\coordinate (c01) at (0.000,2.320);
\coordinate (l010) at (-0.761,2.567);
\coordinate (l011) at (-0.800,2.320);
\coordinate (l012) at (-0.761,2.073);
\coordinate (c02) at (0.000,1.540);
\coordinate (l020) at (-0.761,1.787);
\coordinate (l021) at (-0.800,1.540);
\coordinate (l022) at (-0.761,1.293);
\coordinate (c03) at (0.000,0.760);
\coordinate (l030) at (-0.761,1.007);
\coordinate (l031) at (-0.800,0.760);
\coordinate (l032) at (-0.761,0.513);
\coordinate (c04) at (0.000,-0.020);
\coordinate (l040) at (-0.761,0.227);
\coordinate (l041) at (-0.800,-0.020);
\coordinate (l042) at (-0.761,-0.267);
\coordinate (c05) at (0.000,-0.800);
\coordinate (l050) at (-0.761,-0.553);
\coordinate (l051) at (-0.800,-0.800);
\coordinate (l052) at (-0.761,-1.047);
\coordinate (c06) at (0.000,-1.580);
\coordinate (l060) at (-0.761,-1.333);
\coordinate (l061) at (-0.761,-1.827);
\coordinate (c07) at (0.000,-2.360);
\coordinate (l070) at (-0.761,-2.113);
\coordinate (l071) at (-0.761,-2.607);
\coordinate (c10) at (3.000,3.100);
\coordinate (l100) at (3.761,2.853);
\coordinate (l101) at (3.800,3.100);
\coordinate (l102) at (3.761,3.347);
\coordinate (c11) at (3.000,2.320);
\coordinate (l110) at (3.761,2.073);
\coordinate (l111) at (3.800,2.320);
\coordinate (l112) at (3.761,2.567);
\coordinate (c12) at (3.000,1.540);
\coordinate (l120) at (3.761,1.293);
\coordinate (l121) at (3.800,1.540);
\coordinate (l122) at (3.761,1.787);
\coordinate (c13) at (3.000,0.760);
\coordinate (l130) at (3.761,0.513);
\coordinate (l131) at (3.800,0.760);
\coordinate (l132) at (3.761,1.007);
\coordinate (c14) at (3.000,-0.020);
\coordinate (l140) at (3.761,-0.267);
\coordinate (l141) at (3.800,-0.020);
\coordinate (l142) at (3.761,0.227);
\coordinate (c15) at (3.000,-0.800);
\coordinate (l150) at (3.761,-1.047);
\coordinate (l151) at (3.800,-0.800);
\coordinate (l152) at (3.761,-0.553);
\coordinate (c16) at (3.000,-1.580);
\coordinate (l160) at (3.761,-1.827);
\coordinate (l161) at (3.761,-1.333);
\coordinate (c17) at (3.000,-2.360);
\coordinate (l170) at (3.761,-2.607);
\coordinate (l171) at (3.761,-2.113);
\draw[light] (c00)--(l000);
\draw[light] (c00)--(l001);
\draw[light] (c00)--(l002);
\draw (c01)--(c00);
\draw[light] (c01)--(l010);
\draw[light] (c01)--(l011);
\draw[light] (c01)--(l012);
\draw (c02)--(c01);
\draw[light] (c02)--(l020);
\draw[light] (c02)--(l021);
\draw[light] (c02)--(l022);
\draw (c03)--(c02);
\draw[light] (c03)--(l030);
\draw[light] (c03)--(l031);
\draw[light] (c03)--(l032);
\draw (c04)--(c03);
\draw[light] (c04)--(l040);
\draw[light] (c04)--(l041);
\draw[light] (c04)--(l042);
\draw (c05)--(c04);
\draw[light] (c05)--(l050);
\draw[light] (c05)--(l051);
\draw[light] (c05)--(l052);
\draw (c06)--(c05);
\draw[light] (c06)--(l060);
\draw[light] (c06)--(l061);
\draw (c07)--(c06);
\draw[light] (c07)--(l070);
\draw[light] (c07)--(l071);
\draw[blue] (c10)--(c00);
\draw[light] (c10)--(l100);
\draw[light] (c10)--(l101);
\draw[light] (c10)--(l102);
\draw (c11)--(c10);
\draw[blue] (c11)--(c01);
\draw[light] (c11)--(l110);
\draw[light] (c11)--(l111);
\draw[light] (c11)--(l112);
\draw (c12)--(c11);
\draw[blue] (c12)--(c02);
\draw[light] (c12)--(l120);
\draw[light] (c12)--(l121);
\draw[light] (c12)--(l122);
\draw (c13)--(c12);
\draw[blue] (c13)--(c03);
\draw[light] (c13)--(l130);
\draw[light] (c13)--(l131);
\draw[light] (c13)--(l132);
\draw (c14)--(c13);
\draw[blue] (c14)--(c04);
\draw[light] (c14)--(l140);
\draw[light] (c14)--(l141);
\draw[light] (c14)--(l142);
\draw (c15)--(c14);
\draw[blue] (c15)--(c05);
\draw[light] (c15)--(l150);
\draw[light] (c15)--(l151);
\draw[light] (c15)--(l152);
\draw (c16)--(c15);
\draw[blue] (c16)--(c06);
\draw[light] (c16)--(l160);
\draw[light] (c16)--(l161);
\draw (c17)--(c16);
\draw[blue] (c17)--(c07);
\draw[light] (c17)--(l170);
\draw[light] (c17)--(l171);
\node[core] at (c00) {};
\node[leaf] at (l000) {};
\node[leaf] at (l001) {};
\node[leaf] at (l002) {};
\node[core] at (c01) {};
\node[leaf] at (l010) {};
\node[leaf] at (l011) {};
\node[leaf] at (l012) {};
\node[core] at (c02) {};
\node[leaf] at (l020) {};
\node[leaf] at (l021) {};
\node[leaf] at (l022) {};
\node[core] at (c03) {};
\node[leaf] at (l030) {};
\node[leaf] at (l031) {};
\node[leaf] at (l032) {};
\node[core] at (c04) {};
\node[leaf] at (l040) {};
\node[leaf] at (l041) {};
\node[leaf] at (l042) {};
\node[core] at (c05) {};
\node[leaf] at (l050) {};
\node[leaf] at (l051) {};
\node[leaf] at (l052) {};
\node[core] at (c06) {};
\node[leaf] at (l060) {};
\node[leaf] at (l061) {};
\node[core] at (c07) {};
\node[leaf] at (l070) {};
\node[leaf] at (l071) {};
\node[core] at (c10) {};
\node[leaf] at (l100) {};
\node[leaf] at (l101) {};
\node[leaf] at (l102) {};
\node[core] at (c11) {};
\node[leaf] at (l110) {};
\node[leaf] at (l111) {};
\node[leaf] at (l112) {};
\node[core] at (c12) {};
\node[leaf] at (l120) {};
\node[leaf] at (l121) {};
\node[leaf] at (l122) {};
\node[core] at (c13) {};
\node[leaf] at (l130) {};
\node[leaf] at (l131) {};
\node[leaf] at (l132) {};
\node[core] at (c14) {};
\node[leaf] at (l140) {};
\node[leaf] at (l141) {};
\node[leaf] at (l142) {};
\node[core] at (c15) {};
\node[leaf] at (l150) {};
\node[leaf] at (l151) {};
\node[leaf] at (l152) {};
\node[core] at (c16) {};
\node[leaf] at (l160) {};
\node[leaf] at (l161) {};
\node[core] at (c17) {};
\node[leaf] at (l170) {};
\node[leaf] at (l171) {};
\node at (0.000,-2.800) {block 0};
\node at (3.000,-2.800) {block 1};
\end{tikzpicture}
\caption[The three-prime layered host]{The graph $F_2$ in the 30-label construction: two columns of eight centers, with vertical paths and corresponding-layer edges. Three leaves are attached to each of the first six centers of each column and two to each of the final two. All 60 vertices are drawn.}
\label{fig:three-prime-layered}
\end{figure}

\begin{corollary}\label{cor:extremal-log-cubed}
Let $\operatorname{ex}_{\rm UP}(N)$ denote the maximum number of edges
in a uniformly prime graph of order $N$.  As $N\to\infty$,
\[
\operatorname{ex}_{\rm UP}(N)\geq
\frac{2N(\log N)^3}{45\log2\log3\log5}
-O\bigl(N(\log N)^2\bigr).
\]
In particular,
$\operatorname{ex}_{\rm UP}(N)=\Omega(N(\log N)^3)$.
\end{corollary}

\begin{proof}
Apply the general fixed-support calculation of Corollary~\ref{cor:arbitrary-log-degree} with $B=30$ and supporting prime set $\{2,3,5\}$. The totient and factorial factors give the displayed constant. This is the corresponding instance of the smooth-difference construction, rather than a claim of sharpness for the unrestricted extremal function.
\end{proof}

\section{A four-prime construction and a logarithmic-fourth-power lower bound}\label{nav:sec:four-prime}
\label{sec:four-prime-extremal}

Write
\[
\mathcal D_4(n)=\{2^r3^s5^t7^u<n:r,s,t,u\geq0\}.
\]

\begin{lemma}\label{lem:210-block-capacities}
For every integer $a$, list the $48$ integers relatively prime to
$210$ in the interval $[a,a+209]$ as $c_1<\cdots<c_{48}$.
The other $162$ integers can be partitioned into sets
$L_1,\ldots,L_{48}$ such that
\[
|L_j|=4\quad(1\leq j\leq18),\qquad
|L_j|=3\quad(19\leq j\leq48),
\]
and $\gcd(c_j,\ell)=1$ for all $\ell\in L_j$.
Furthermore $\gcd(c_j,c_{j+1})=1$ for $1\leq j<48$.
\end{lemma}

\begin{proof}
The ordered offsets of the centers depend only on $a\bmod210$.
Consecutive center offsets differ by one of $2,4,6,8,10$;
these differences have prime factors only among $2,3,5,7$.
Each center is relatively prime to $210$, so consecutive centers
are coprime.

For each residue $a\in\{1,\ldots,210\}$, form a bipartite graph
whose left vertices are the $162$ noncenter offsets and whose right
vertices are the $48$ center offsets.  Join offset $i$ to center
$j$ precisely when $|i-j|>0$ has no prime factor outside
$\{2,3,5,7\}$.  Assign right capacities $4$ to the first $18$
centers and $3$ to the remaining $30$ centers.  Exact integral
maximum-flow computations give a flow of value $162$ in each of
the $210$ instances.  Since the total right capacity is $162$,
this provides the required partition.  The finite certificate is
implemented by the accompanying program
\texttt{verify\_four\_prime\_210block.py}; it reconstructs each
assignment and independently checks the capacities and integer gcds.
Periodicity modulo $210$ completes the proof for arbitrary $a$.
\end{proof}

\begin{theorem}\label{thm:four-prime-extremal}
For every $n\geq2$, there exists a connected uniformly prime graph
$G_n$ of order $210n$ with
\[
|E(G_n)|=209n+48\sum_{d\in\mathcal D_4(n)}(n-d).
\]
\end{theorem}

\begin{proof}
Let $H_n$ be the graph on $\{0,\ldots,n-1\}$ with edges at
index differences in $\mathcal D_4(n)$.  Take $48$ copies of
$H_n$, with centers $v_{i,j}$ for $0\leq i<n$ and
$1\leq j\leq48$.  Within each index $i$, join the centers
$v_{i,1},\ldots,v_{i,48}$ in a path.  Attach four pendant
vertices to $v_{i,j}$ for $j\leq18$, and three to each of the
remaining centers.  Each index block has $48+162=210$ vertices.

For any starting label $a$, partition $[a,a+210n-1]$ into blocks
$[a+210i,a+210i+209]$.  Label the $48$ centers in block $i$ by
the integers relatively prime to $210$, in increasing order,
and distribute the other labels to their leaves by
Lemma~\ref{lem:210-block-capacities}.  For any fixed center layer
$j$, the labels in consecutive index blocks differ by multiples
of $210$; in particular, for an edge with index difference
$d\in\mathcal D_4(n)$ the label difference is $210d$.
Both endpoint labels are coprime to $210$, hence to one another.
The within-block path edges and pendant edges are coprime by the
lemma.  This proves uniform primality.

The graph is connected since $H_n$ contains all index-difference-one
edges, and the $48$ layers are connected by the within-block paths.
There are $48\sum_{d\in\mathcal D_4(n)}(n-d)$ backbone edges,
$47n$ within-block center edges, and $162n$ pendant edges.
\end{proof}

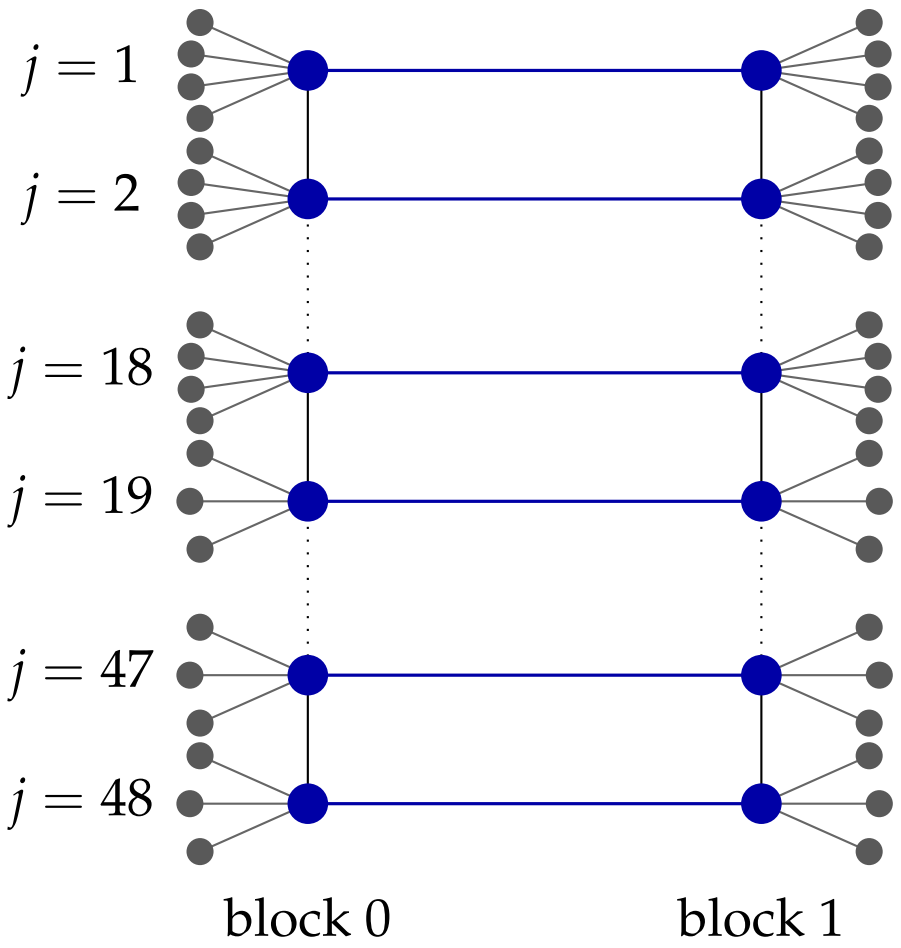
\begin{figure}[!htbp]
\centering
\begin{tikzpicture}[x=1cm,y=1cm,font=\small,dot/.style={circle,fill=black,inner sep=2pt},core/.style={circle,fill=blue!65!black,inner sep=2.7pt},leaf/.style={circle,fill=black!65,inner sep=1.8pt},term/.style={circle,fill=teal!70!black,inner sep=2.8pt},num/.style={circle,draw,fill=white,inner sep=1.5pt,minimum size=5.5mm},numblue/.style={num,draw=blue!70!black,fill=blue!9},numred/.style={num,draw=red!65!black,fill=red!8},boxnode/.style={rectangle,rounded corners=2pt,draw,fill=white,inner sep=3pt},blue/.style={blue!65!black,semithick},light/.style={black!60},red/.style={red!65!black,semithick}]
\coordinate (v0j1) at (0.000,2.500);
\coordinate (f0j10) at (-0.713,2.817);
\coordinate (f0j11) at (-0.772,2.609);
\coordinate (f0j12) at (-0.772,2.391);
\coordinate (f0j13) at (-0.713,2.183);
\coordinate (v0j2) at (0.000,1.650);
\coordinate (f0j20) at (-0.713,1.967);
\coordinate (f0j21) at (-0.772,1.759);
\coordinate (f0j22) at (-0.772,1.541);
\coordinate (f0j23) at (-0.713,1.333);
\coordinate (v0j18) at (0.000,0.500);
\coordinate (f0j180) at (-0.713,0.817);
\coordinate (f0j181) at (-0.772,0.609);
\coordinate (f0j182) at (-0.772,0.391);
\coordinate (f0j183) at (-0.713,0.183);
\coordinate (v0j19) at (0.000,-0.350);
\coordinate (f0j190) at (-0.713,-0.033);
\coordinate (f0j191) at (-0.780,-0.350);
\coordinate (f0j192) at (-0.713,-0.667);
\coordinate (v0j47) at (0.000,-1.500);
\coordinate (f0j470) at (-0.713,-1.183);
\coordinate (f0j471) at (-0.780,-1.500);
\coordinate (f0j472) at (-0.713,-1.817);
\coordinate (v0j48) at (0.000,-2.350);
\coordinate (f0j480) at (-0.713,-2.033);
\coordinate (f0j481) at (-0.780,-2.350);
\coordinate (f0j482) at (-0.713,-2.667);
\coordinate (v1j1) at (3.000,2.500);
\coordinate (f1j10) at (3.713,2.183);
\coordinate (f1j11) at (3.772,2.391);
\coordinate (f1j12) at (3.772,2.609);
\coordinate (f1j13) at (3.713,2.817);
\coordinate (v1j2) at (3.000,1.650);
\coordinate (f1j20) at (3.713,1.333);
\coordinate (f1j21) at (3.772,1.541);
\coordinate (f1j22) at (3.772,1.759);
\coordinate (f1j23) at (3.713,1.967);
\coordinate (v1j18) at (3.000,0.500);
\coordinate (f1j180) at (3.713,0.183);
\coordinate (f1j181) at (3.772,0.391);
\coordinate (f1j182) at (3.772,0.609);
\coordinate (f1j183) at (3.713,0.817);
\coordinate (v1j19) at (3.000,-0.350);
\coordinate (f1j190) at (3.713,-0.667);
\coordinate (f1j191) at (3.780,-0.350);
\coordinate (f1j192) at (3.713,-0.033);
\coordinate (v1j47) at (3.000,-1.500);
\coordinate (f1j470) at (3.713,-1.817);
\coordinate (f1j471) at (3.780,-1.500);
\coordinate (f1j472) at (3.713,-1.183);
\coordinate (v1j48) at (3.000,-2.350);
\coordinate (f1j480) at (3.713,-2.667);
\coordinate (f1j481) at (3.780,-2.350);
\coordinate (f1j482) at (3.713,-2.033);
\draw[light] (v0j1)--(f0j10);
\draw[light] (v0j1)--(f0j11);
\draw[light] (v0j1)--(f0j12);
\draw[light] (v0j1)--(f0j13);
\draw[light] (v0j2)--(f0j20);
\draw[light] (v0j2)--(f0j21);
\draw[light] (v0j2)--(f0j22);
\draw[light] (v0j2)--(f0j23);
\draw[light] (v0j18)--(f0j180);
\draw[light] (v0j18)--(f0j181);
\draw[light] (v0j18)--(f0j182);
\draw[light] (v0j18)--(f0j183);
\draw[light] (v0j19)--(f0j190);
\draw[light] (v0j19)--(f0j191);
\draw[light] (v0j19)--(f0j192);
\draw[light] (v0j47)--(f0j470);
\draw[light] (v0j47)--(f0j471);
\draw[light] (v0j47)--(f0j472);
\draw[light] (v0j48)--(f0j480);
\draw[light] (v0j48)--(f0j481);
\draw[light] (v0j48)--(f0j482);
\draw (v0j1)--(v0j2);
\draw[dotted] (v0j2)--(v0j18);
\draw (v0j18)--(v0j19);
\draw[dotted] (v0j19)--(v0j47);
\draw (v0j47)--(v0j48);
\draw[light] (v1j1)--(f1j10);
\draw[light] (v1j1)--(f1j11);
\draw[light] (v1j1)--(f1j12);
\draw[light] (v1j1)--(f1j13);
\draw[blue] (v1j1)--(v0j1);
\draw[light] (v1j2)--(f1j20);
\draw[light] (v1j2)--(f1j21);
\draw[light] (v1j2)--(f1j22);
\draw[light] (v1j2)--(f1j23);
\draw[blue] (v1j2)--(v0j2);
\draw[light] (v1j18)--(f1j180);
\draw[light] (v1j18)--(f1j181);
\draw[light] (v1j18)--(f1j182);
\draw[light] (v1j18)--(f1j183);
\draw[blue] (v1j18)--(v0j18);
\draw[light] (v1j19)--(f1j190);
\draw[light] (v1j19)--(f1j191);
\draw[light] (v1j19)--(f1j192);
\draw[blue] (v1j19)--(v0j19);
\draw[light] (v1j47)--(f1j470);
\draw[light] (v1j47)--(f1j471);
\draw[light] (v1j47)--(f1j472);
\draw[blue] (v1j47)--(v0j47);
\draw[light] (v1j48)--(f1j480);
\draw[light] (v1j48)--(f1j481);
\draw[light] (v1j48)--(f1j482);
\draw[blue] (v1j48)--(v0j48);
\draw (v1j1)--(v1j2);
\draw[dotted] (v1j2)--(v1j18);
\draw (v1j18)--(v1j19);
\draw[dotted] (v1j19)--(v1j47);
\draw (v1j47)--(v1j48);
\node[core] at (v0j1) {};
\node[leaf] at (f0j10) {};
\node[leaf] at (f0j11) {};
\node[leaf] at (f0j12) {};
\node[leaf] at (f0j13) {};
\node[core] at (v0j2) {};
\node[leaf] at (f0j20) {};
\node[leaf] at (f0j21) {};
\node[leaf] at (f0j22) {};
\node[leaf] at (f0j23) {};
\node[core] at (v0j18) {};
\node[leaf] at (f0j180) {};
\node[leaf] at (f0j181) {};
\node[leaf] at (f0j182) {};
\node[leaf] at (f0j183) {};
\node[core] at (v0j19) {};
\node[leaf] at (f0j190) {};
\node[leaf] at (f0j191) {};
\node[leaf] at (f0j192) {};
\node[core] at (v0j47) {};
\node[leaf] at (f0j470) {};
\node[leaf] at (f0j471) {};
\node[leaf] at (f0j472) {};
\node[core] at (v0j48) {};
\node[leaf] at (f0j480) {};
\node[leaf] at (f0j481) {};
\node[leaf] at (f0j482) {};
\node[core] at (v1j1) {};
\node[leaf] at (f1j10) {};
\node[leaf] at (f1j11) {};
\node[leaf] at (f1j12) {};
\node[leaf] at (f1j13) {};
\node[core] at (v1j2) {};
\node[leaf] at (f1j20) {};
\node[leaf] at (f1j21) {};
\node[leaf] at (f1j22) {};
\node[leaf] at (f1j23) {};
\node[core] at (v1j18) {};
\node[leaf] at (f1j180) {};
\node[leaf] at (f1j181) {};
\node[leaf] at (f1j182) {};
\node[leaf] at (f1j183) {};
\node[core] at (v1j19) {};
\node[leaf] at (f1j190) {};
\node[leaf] at (f1j191) {};
\node[leaf] at (f1j192) {};
\node[core] at (v1j47) {};
\node[leaf] at (f1j470) {};
\node[leaf] at (f1j471) {};
\node[leaf] at (f1j472) {};
\node[core] at (v1j48) {};
\node[leaf] at (f1j480) {};
\node[leaf] at (f1j481) {};
\node[leaf] at (f1j482) {};
\node at (0.000,-3.100) {block 0};
\node at (3.000,-3.100) {block 1};
\node at (-1.500,2.500) {$j=1$};
\node at (-1.500,1.650) {$j=2$};
\node at (-1.500,0.500) {$j=18$};
\node at (-1.500,-0.350) {$j=19$};
\node at (-1.500,-1.500) {$j=47$};
\node at (-1.500,-2.350) {$j=48$};
\end{tikzpicture}
\caption[The four-prime layered host]{The 210-label construction for two index blocks, drawn schematically. In every column, 48 centers form a path; layers $1$ through $18$ have four leaves and layers $19$ through $48$ have three. Blue edges join corresponding layers. Dotted segments suppress intervening center-path vertices and their leaves.}
\label{fig:four-prime-layered}
\end{figure}

\begin{corollary}\label{cor:extremal-log-four}
For $N\to\infty$,
\[
\operatorname{ex}_{\rm UP}(N)\geq
\frac{N(\log N)^4}{105\log2\log3\log5\log7}
-O\bigl(N(\log N)^3\bigr).
\]
In particular,
$\operatorname{ex}_{\rm UP}(N)=\Omega(N(\log N)^4)$.
\end{corollary}

\begin{proof}
Apply the general fixed-support calculation of Corollary~\ref{cor:arbitrary-log-degree} with $B=210$ and supporting prime set $\{2,3,5,7\}$. The totient and factorial factors give the displayed constant. This is the corresponding instance of the smooth-difference construction, rather than a claim of sharpness for the unrestricted extremal function.
\end{proof}

\section{Arbitrary prime sets and growing-prime extremal bounds}\label{nav:sec:smooth}
\label{sec:arbitrary-prime-extremal}
\begin{definition}[Arbitrary smooth distance sets]\label{def:smooth-distance}
For a squarefree integer $B=p_1\cdots p_k$, where the $p_j$ are
 distinct primes, put
\[
D_B(n)=\{d\in\mathbb Z:1\le d<n,\ p\mid d\Rightarrow p\mid B
\text{ for every prime }p\}.
\]
\end{definition}
Throughout this section logarithms are natural. The extremal function
$\operatorname{ex}_{\rm UP}(N)$ allows disconnected graphs.

\begin{theorem}\label{thm:arbitrary-prime-extremal}
For every such $B$ and every $n\ge2$, there is a uniformly prime graph
of order $Bn$ with exactly
\[
\varphi(B)\sum_{d\in D_B(n)}(n-d)
\]
edges.
\end{theorem}
\begin{proof}
Let $H$ have vertex set $\{0,\ldots,n-1\}$ and edges between indices
whose absolute difference belongs to $D_B(n)$. Take $\varphi(B)$
disjoint copies of $H$ and $n(B-\varphi(B))$ isolated vertices.
For an arbitrary positive starting integer $a$, divide the labeling
interval into blocks $\{a+Bi,\ldots,a+Bi+B-1\}$, $0\le i<n$.
The offsets $t_1<\cdots<t_{\varphi(B)}$ of the labels coprime to $B$
are identical in every block. Assign $a+Bi+t_j$ to vertex $i$ in
copy $j$, and assign the remaining labels bijectively to the isolated
vertices. Every edge has label difference $Bd$ with $d\in D_B(n)$.
All prime divisors of this difference divide $B$, while both labels
are coprime to $B$. Thus every edge has coprime labels. Counting
edges by positive differences proves the formula.
\end{proof}

\begin{figure}[!htbp]
\centering
\begin{tikzpicture}[x=1cm,y=1cm,font=\small,dot/.style={circle,fill=black,inner sep=2pt},core/.style={circle,fill=blue!65!black,inner sep=2.7pt},leaf/.style={circle,fill=black!65,inner sep=1.8pt},term/.style={circle,fill=teal!70!black,inner sep=2.8pt},num/.style={circle,draw,fill=white,inner sep=1.5pt,minimum size=5.5mm},numblue/.style={num,draw=blue!70!black,fill=blue!9},numred/.style={num,draw=red!65!black,fill=red!8},boxnode/.style={rectangle,rounded corners=2pt,draw,fill=white,inner sep=3pt},blue/.style={blue!65!black,semithick},light/.style={black!60},red/.style={red!65!black,semithick}]
\coordinate (k0v0) at (0.000,1.430);
\coordinate (k0v1) at (-0.730,0.700);
\coordinate (k0v2) at (-0.000,-0.030);
\coordinate (k0v3) at (0.730,0.700);
\coordinate (k1v0) at (2.500,1.430);
\coordinate (k1v1) at (1.770,0.700);
\coordinate (k1v2) at (2.500,-0.030);
\coordinate (k1v3) at (3.230,0.700);
\coordinate (z00) at (4.600,1.400);
\coordinate (z01) at (4.600,0.920);
\coordinate (z02) at (4.600,0.440);
\coordinate (z03) at (4.600,-0.040);
\coordinate (z10) at (5.080,1.400);
\coordinate (z11) at (5.080,0.920);
\coordinate (z12) at (5.080,0.440);
\coordinate (z13) at (5.080,-0.040);
\coordinate (z20) at (5.560,1.400);
\coordinate (z21) at (5.560,0.920);
\coordinate (z22) at (5.560,0.440);
\coordinate (z23) at (5.560,-0.040);
\coordinate (z30) at (6.040,1.400);
\coordinate (z31) at (6.040,0.920);
\coordinate (z32) at (6.040,0.440);
\coordinate (z33) at (6.040,-0.040);
\draw[blue] (k0v0)--(k0v1);
\draw[blue] (k0v0)--(k0v2);
\draw[blue] (k0v0)--(k0v3);
\draw[blue] (k0v1)--(k0v2);
\draw[blue] (k0v1)--(k0v3);
\draw[blue] (k0v2)--(k0v3);
\draw[blue] (k1v0)--(k1v1);
\draw[blue] (k1v0)--(k1v2);
\draw[blue] (k1v0)--(k1v3);
\draw[blue] (k1v1)--(k1v2);
\draw[blue] (k1v1)--(k1v3);
\draw[blue] (k1v2)--(k1v3);
\node[core] at (k0v0) {};
\node[core] at (k0v1) {};
\node[core] at (k0v2) {};
\node[core] at (k0v3) {};
\node[core] at (k1v0) {};
\node[core] at (k1v1) {};
\node[core] at (k1v2) {};
\node[core] at (k1v3) {};
\node[dot] at (z00) {};
\node[dot] at (z01) {};
\node[dot] at (z02) {};
\node[dot] at (z03) {};
\node[dot] at (z10) {};
\node[dot] at (z11) {};
\node[dot] at (z12) {};
\node[dot] at (z13) {};
\node[dot] at (z20) {};
\node[dot] at (z21) {};
\node[dot] at (z22) {};
\node[dot] at (z23) {};
\node[dot] at (z30) {};
\node[dot] at (z31) {};
\node[dot] at (z32) {};
\node[dot] at (z33) {};
\node at (1.250,-0.600) {two copies of $K_4$};
\node at (5.300,-0.600) {16 isolates};
\end{tikzpicture}
\caption[Disconnected smooth-distance host]{Example of Theorem~\ref{thm:arbitrary-prime-extremal} with $B=6$ and $n=4$: two copies of the smooth-distance graph $K_4$ and sixteen isolated vertices, giving order 24.}
\label{fig:disconnected-smooth-host}
\end{figure}
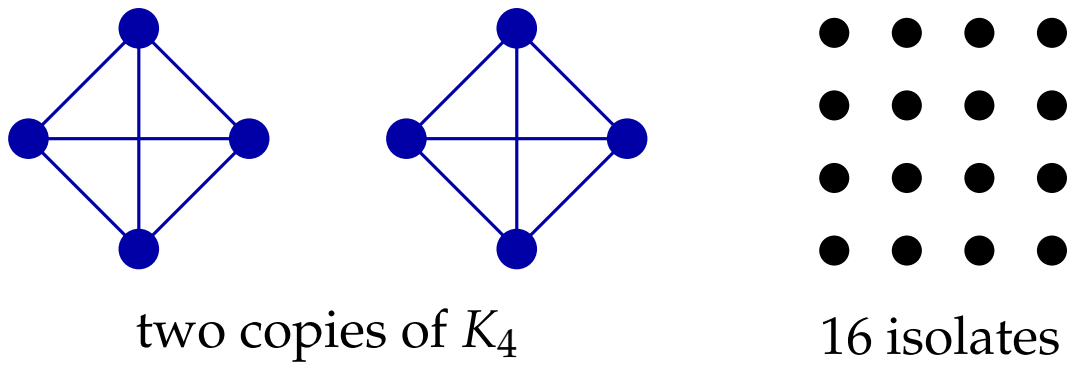

\Needspace{5\baselineskip}
\begin{corollary}\label{cor:arbitrary-log-degree}
For every fixed set of $k$ distinct primes and $B=p_1\cdots p_k$,
there is a constant $C>0$ depending only on the prime set such that,
for all sufficiently large $N$,
\[
\operatorname{ex}_{\rm UP}(N)\ge
\frac{\varphi(B)N(\log N)^k}{B k!\prod_{j=1}^k\log p_j}
-CN(\log N)^{k-1}.
\]
In particular, for every fixed real $A>0$,
\[
\lim_{N\to\infty}\frac{\operatorname{ex}_{\rm UP}(N)}{N(\log N)^A}
=\infty.
\]
\end{corollary}
\begin{proof}
Write $L=\log n$ and $w_j=\log p_j$. By unique factorization,
$|D_B(n)|$ counts nonnegative integer vectors $e$ with
$\sum_j w_je_j<L$. The union of the half-open unit cubes based at
these vectors contains the nonnegative simplex of threshold $L$
and is contained in the simplex of threshold $L+\sum_jw_j$.
Comparing volumes gives
\[
|D_B(n)|=\frac{L^k}{k!\prod_jw_j}+O(L^{k-1}).
\]
For fixed first $k-1$ exponents, summing the admissible powers of
$p_k$, multiplied by the product of the other prime powers, gives
less than $np_k/(p_k-1)$. There are $O(L^{k-1})$ choices of the
first $k-1$ exponents (one choice if $k=1$). Thus
$\sum_{d\in D_B(n)}d=O(nL^{k-1})$.
Apply Theorem~\ref{thm:arbitrary-prime-extremal} with
$n=\lfloor N/B\rfloor$, adding $N-Bn$ isolated vertices. This
preserves uniform primality by assigning the extra labels at the end
of each interval to the added vertices. Since $B$ is fixed,
$n=N/B+O(1)$ and $\log n=\log N+O(1)$, yielding the bound.
For the limit choose a fixed integer $k>A$ and divide by
$N(\log N)^A$.
\end{proof}

\begin{theorem}\label{thm:growing-prime-extremal}
Let $p_j$ denote the $j$th prime and $B_k=\prod_{j=1}^k p_j$.
For any integers $m,k\ge1$ and $N\ge2B_k^{m+1}$,
\[
\operatorname{ex}_{\rm UP}(N)\ge
\frac{\varphi(B_k)}2\left\lfloor\frac{N}{B_k}\right\rfloor(m+1)^k.
\]
Consequently,
\[
\liminf_{N\to\infty}\frac{\log\log N}{\log N}
\log\left(\frac{\operatorname{ex}_{\rm UP}(N)}N\right)
\ge\frac{\log3}{3}.
\]
\end{theorem}
\begin{proof}
Put $n=\lfloor N/B_k\rfloor$. Then $n\ge2B_k^m$. The $(m+1)^k$
distinct products $\prod_{j=1}^k p_j^{e_j}$ with $0\le e_j\le m$
all belong to $D_{B_k}(n)$ and are at most $n/2$. Each contributes
at least $n/2$ to the sum in Theorem~\ref{thm:arbitrary-prime-extremal}.
Padding with isolated vertices gives the finite bound.

Fix $m$ and choose $k$ maximally subject to $2B_k^{m+1}\le N$.
The prime number theorem gives $\log B_k\sim k\log k$ and
$\log p_{k+1}=O(\log k)$. Maximality therefore implies
$\log B_k\sim\log N/(m+1)$ and hence
\[
k\sim\frac{\log N}{(m+1)\log\log N}.
\]
The totient factor is negligible on this scale: since $p_j\ge j+1$,
\[
1\ge\frac{\varphi(B_k)}{B_k}
=\prod_{j=1}^k(1-1/p_j)\ge\frac1{k+1}.
\]
Also $nB_k/N\to1$, because $B_k\le(N/2)^{1/(m+1)}$.
Taking logarithms in the finite bound and dividing by
$\log N/\log\log N$ gives a limit inferior at least
$\log(m+1)/(m+1)$. Choosing $m=2$ proves the result.
Indeed, $\log x/x$ increases up to $e$ and decreases thereafter,
so $m=2$ maximizes this coefficient among positive integer $m$.
\end{proof}

\subsection{Optimal asymptotics within the smooth-difference construction}
\begin{definition}[Restricted smooth-difference extremal function]\label{def:restricted-extremal}
For $N\ge4$ define
\[
M(N)=\max_{\substack{2\le B\le N/2\\ B\text{ squarefree}}}
\varphi(B)\sum_{d\in D_B(\lfloor N/B\rfloor)}(\lfloor N/B\rfloor-d).
\]
\end{definition}
By Theorem~\ref{thm:arbitrary-prime-extremal} and padding with isolated
vertices, $M(N)\le\operatorname{ex}_{\rm UP}(N)$.

\begin{theorem}\label{thm:smooth-optimal}
The extremal function of the smooth-difference construction satisfies
\[
\lim_{N\to\infty}\frac{\log\log N}{\log N}
\log\frac{M(N)}N=\log2.
\]
In particular, for every fixed $\varepsilon>0$ and all sufficiently large $N$,
\[
\operatorname{ex}_{\rm UP}(N)\ge N\exp\left((\log2-\varepsilon)
\frac{\log N}{\log\log N}\right).
\]
\end{theorem}
\begin{proof}
For the lower bound choose $k$ maximally subject to $2B_kp_k^k\le N$,
where $B_k=\prod_{j=1}^kp_j$, and put $n=\lfloor N/B_k\rfloor$.
Then $n\ge2p_k^k$. Every nonnegative integer vector $(e_1,\ldots,e_k)$
with $\sum_j e_j\le k$ gives a distinct difference
$d=\prod_j p_j^{e_j}\le p_k^k\le n/2$ in $D_{B_k}(n)$.
By stars and bars there are $\binom{2k}{k}$ such differences. Hence
\[
M(N)\ge\frac{n\varphi(B_k)}2\binom{2k}{k}.
\]
Maximality gives $2B_kp_k^k\le N<2B_{k+1}p_{k+1}^{k+1}$.
The prime number theorem implies $\log B_k\sim k\log k$ and
$\log p_k\sim\log k$. Both bounding logarithms are asymptotic to
$2k\log k$, so $k\sim\log N/(2\log\log N)$.
Moreover, $B_k^2\le B_kp_k^k\le N/2$, so $nB_k/N\to1$.
Using $\varphi(B_k)/B_k\ge1/(k+1)$ and Stirling's formula yields
\[
\log\frac{M(N)}N\ge 2k\log2-O(\log k).
\]
This proves the required limit inferior.

For the upper bound, write $L=\log N$, $\ell=\log L$ and fix
$\delta>0$. Put $\sigma=(\log2+\delta)/\ell$ for sufficiently large $N$.
For any admissible $B$ and $n=\lfloor N/B\rfloor$, the number
$\Psi_B(n)$ of positive integers at most $n$ with all prime divisors
in $B$ satisfies Rankin's inequality
\[
\Psi_B(n)\le n^\sigma\prod_{p\mid B}(1-p^{-\sigma})^{-1}.
\]
Indeed, each counted integer $d$ contributes at least one to the sum
of $(n/d)^\sigma$ over all positive integers supported on those primes;
expanding the finite Euler product proves the inequality.
Writing $M_B(N)$ for the expression maximized in $M(N)$, we have
$M_B(N)\le n\varphi(B)\Psi_B(n)\le N\Psi_B(n)$. Thus
\[
\log\frac{M_B(N)}N\le\sigma\log n+
\sum_{p\mid B}-\log(1-p^{-\sigma}).
\]
Choose $0<\eta<\delta/(\log2+\delta)$ and set $y=L^{1-\eta}$.
For primes $p\le y$ each summand is bounded by
$-\log(1-2^{-\sigma})=O(\log\ell)$, so their total is
$O(L^{1-\eta}\log\ell)=o(L/\ell)$, uniformly in $B$.
For $p>y$, we have $\sigma\log p>(\log2+\delta)(1-\eta)>\log2$.
Consequently $p^{-\sigma}<1/2$ and
$-\log(1-p^{-\sigma})\le\sigma\log p$.
Since $B$ is squarefree, the large-prime sum is at most $\sigma\log B$.
Combining these bounds gives
\[
\log\frac{M_B(N)}N\le\sigma\log(nB)+o(L/\ell)
\le(\log2+\delta+o(1))L/\ell.
\]
The error depends on the fixed $\delta,\eta$, but not on $B$.
Taking the maximum over $B$, then the limit superior and finally
letting $\delta\downarrow0$, proves the matching upper bound.
\end{proof}

Theorem~\ref{thm:smooth-optimal} determines the leading exponential
coefficient for the specified construction only. It does not give a
matching upper bound for all uniformly prime graphs. The next section establishes the lower bound even under a connectivity requirement.

\section{Connected constructions with growing prime sets}\label{nav:sec:connected-smooth}
\label{sec:connected-growing}
Let $\operatorname{ex}_{\rm UP}^{\rm conn}(N)$ denote the maximum number of edges in a connected uniformly prime graph of order $N$. We use a connected local graph with two distinct distinguished vertices to retain the leading exponential coefficient of the preceding construction, applying the ordering in Lemma~\ref{lem:flexible-endpoint}.

\begin{definition}[Primorial Jacobsthal function]\label{def:jacobsthal}
Let $B_k=\prod_{j=1}^k p_j$, where $p_j$ is the $j$th prime. Let $h(k)$ be the least length of an interval guaranteed to contain an integer coprime to $B_k$.
\end{definition}

Iwaniec's bound~\cite{Iwaniec1978} gives $h(k)=O(k^2(\log k)^2)$ as $k\to\infty$; for $k=1$, $h(1)=2$. Let $L_k$ be the smallest power of two with $L_k\ge h(k)+2$. Then $L_k\ge4$ and $L_k<2(h(k)+2)$, so $\log L_k=O(\log k)$ as $k\to\infty$.

\begin{lemma}\label{lem:connected-local}
Put $L=L_k=2q$. The corona of a path $P_q$ with one leaf attached to each vertex has a prime labeling on every interval of length $L$ in which the first backbone endpoint receives the smallest odd integer of the interval and the last backbone endpoint receives a label coprime to $B_k$.
\end{lemma}
\begin{proof}
Partition the interval into consecutive pairs, with odd elements $b+2i$ for $0\le i<q$. The last $L-2$ integers contain a label coprime to $B_k$, which is odd since $2\mid B_k$. It is therefore $b+2t$ for some $1\le t<q$. Use Lemma~\ref{lem:flexible-endpoint} to order the odd elements along the backbone from $b$ to $b+2t$. Assign the even element of each pair to the leaf of its odd partner. Backbone differences are two or four and both labels are odd; leaf differences are one. All edge labels are coprime.
\end{proof}

\begin{theorem}\label{thm:connected-growing}
For every $k\ge1$ and $n\ge2$ there exists a connected uniformly prime graph of order $L_kB_kn$ with exactly
\[
L_kB_kn-1+B_k\sum_{d\in D_{B_k}(n)}(n-d)
\]
edges.
\end{theorem}
\begin{proof}
Write $L=L_k$, $B=B_k$. Take $Bn$ copies of the local graph from Lemma~\ref{lem:connected-local}, indexed by $(i,j)$ with $0\le i<n$, $0\le j<B$, in lexicographic order. Join the first backbone endpoints of successive copies in this order. The resulting graph is a spanning tree. For each fixed $j$, additionally join the last backbone endpoints of copies $(i,j)$ and $(i',j)$ whenever $|i-i'|\in D_B(n)$.

For a starting integer $a$, partition the interval into blocks of length $L$ in the same order. Choose local labelings for the first $B$ blocks by Lemma~\ref{lem:connected-local}, and translate these labelings by $iLB$ in group $i$. The local edge differences are one, two or four, so the translated local labelings remain valid. The first endpoints of successive blocks are odd and differ by $L$, a power of two. The last endpoints in a fixed layer $j$ are coprime to $B$, and the difference across an additional edge is $LB|i-i'|$, whose prime factors all divide $B$. Thus each additional edge is coprime as well. All labels are used once. The two distinguished endpoints are distinct since $q\ge2$, so the additional edges do not overlap the spanning tree edges. Counting the tree edges and the additional edges gives the formula.
\end{proof}

\begin{figure}[!htbp]
\centering
\begin{tikzpicture}[x=1cm,y=1cm,font=\small,dot/.style={circle,fill=black,inner sep=2pt},core/.style={circle,fill=blue!65!black,inner sep=2.7pt},leaf/.style={circle,fill=black!65,inner sep=1.8pt},term/.style={circle,fill=teal!70!black,inner sep=2.8pt},num/.style={circle,draw,fill=white,inner sep=1.5pt,minimum size=5.5mm},numblue/.style={num,draw=blue!70!black,fill=blue!9},numred/.style={num,draw=red!65!black,fill=red!8},boxnode/.style={rectangle,rounded corners=2pt,draw,fill=white,inner sep=3pt},blue/.style={blue!65!black,semithick},light/.style={black!60},red/.style={red!65!black,semithick}]
\coordinate (f0) at (0.000,0.000);
\coordinate (l0) at (0.000,1.150);
\coordinate (a00) at (0.000,-0.550);
\coordinate (b00) at (0.444,0.777);
\coordinate (f1) at (1.350,0.000);
\coordinate (l1) at (1.350,1.150);
\coordinate (a10) at (1.350,-0.550);
\coordinate (b10) at (1.794,0.777);
\coordinate (f2) at (2.700,0.000);
\coordinate (l2) at (2.700,1.150);
\coordinate (a20) at (2.700,-0.550);
\coordinate (b20) at (3.144,0.777);
\coordinate (f3) at (4.050,0.000);
\coordinate (l3) at (4.050,1.150);
\coordinate (a30) at (4.050,-0.550);
\coordinate (b30) at (4.494,0.777);
\coordinate (f4) at (5.400,0.000);
\coordinate (l4) at (5.400,1.150);
\coordinate (a40) at (5.400,-0.550);
\coordinate (b40) at (5.844,0.777);
\coordinate (f5) at (6.750,0.000);
\coordinate (l5) at (6.750,1.150);
\coordinate (a50) at (6.750,-0.550);
\coordinate (b50) at (7.194,0.777);
\draw (f0)--(l0);
\draw[light] (f0)--(a00);
\draw[light] (l0)--(b00);
\draw (f1)--(l1);
\draw[light] (f1)--(a10);
\draw[light] (l1)--(b10);
\draw (f2)--(l2);
\draw[light] (f2)--(a20);
\draw[light] (l2)--(b20);
\draw (f3)--(l3);
\draw[light] (f3)--(a30);
\draw[light] (l3)--(b30);
\draw (f4)--(l4);
\draw[light] (f4)--(a40);
\draw[light] (l4)--(b40);
\draw (f5)--(l5);
\draw[light] (f5)--(a50);
\draw[light] (l5)--(b50);
\draw (f0)--(f1);
\draw (f1)--(f2);
\draw (f2)--(f3);
\draw (f3)--(f4);
\draw (f4)--(f5);
\draw[blue] (l0) to[bend left=22] (l2);
\draw[blue] (l0) to[bend left=30] (l4);
\draw[blue] (l1) to[bend left=22] (l3);
\draw[blue] (l1) to[bend left=30] (l5);
\draw[blue] (l2) to[bend left=22] (l4);
\draw[blue] (l3) to[bend left=22] (l5);
\node[dot] at (f0) {};
\node[core] at (l0) {};
\node[leaf] at (a00) {};
\node[leaf] at (b00) {};
\node[dot] at (f1) {};
\node[core] at (l1) {};
\node[leaf] at (a10) {};
\node[leaf] at (b10) {};
\node[dot] at (f2) {};
\node[core] at (l2) {};
\node[leaf] at (a20) {};
\node[leaf] at (b20) {};
\node[dot] at (f3) {};
\node[core] at (l3) {};
\node[leaf] at (a30) {};
\node[leaf] at (b30) {};
\node[dot] at (f4) {};
\node[core] at (l4) {};
\node[leaf] at (a40) {};
\node[leaf] at (b40) {};
\node[dot] at (f5) {};
\node[core] at (l5) {};
\node[leaf] at (a50) {};
\node[leaf] at (b50) {};
\node at (0.675,-1.050) {$i=0$};
\node at (3.375,-1.050) {$i=1$};
\node at (6.075,-1.050) {$i=2$};
\end{tikzpicture}
\caption[Connected smooth-distance host]{A small connected smooth-difference host with $B_1=2$, $L_1=4$, $n=3$. Six path coronas have a chain of first endpoints (black); the last endpoints in the two layers have the blue dyadic edges. The graph has 24 vertices.}
\label{fig:connected-smooth-layers}
\end{figure}
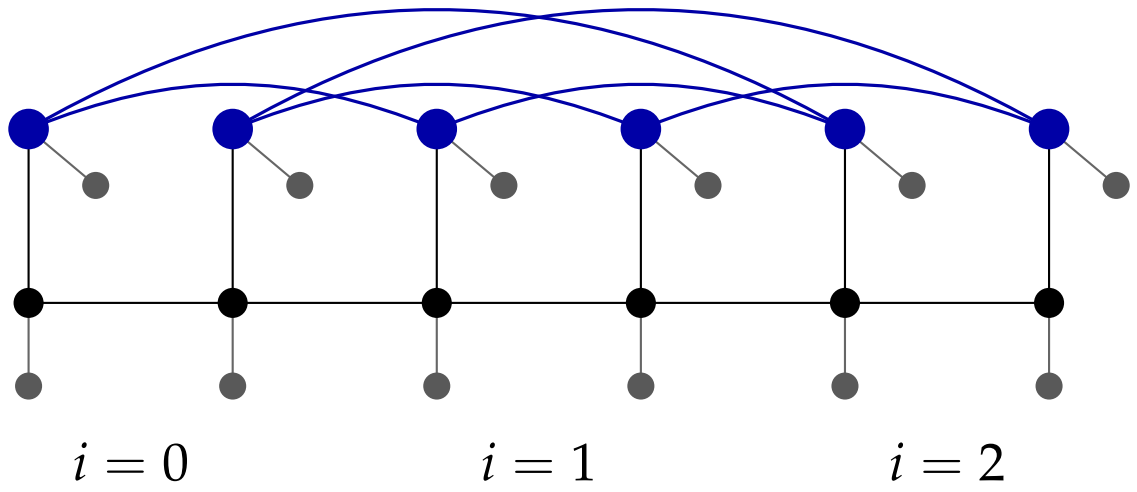

\begin{theorem}\label{thm:connected-asymptotic}
We have
\[
\liminf_{N\to\infty}\frac{\log\log N}{\log N}
\log\frac{\operatorname{ex}_{\rm UP}^{\rm conn}(N)}{N}\ge\log2.
\]
\end{theorem}
\begin{proof}
Choose $k$ maximally subject to $2L_kB_kp_k^k\le N$ and put $n=\lfloor N/(L_kB_k)\rfloor$. Then $n\ge2p_k^k$. The $\binom{2k}{k}$ exponent vectors with nonnegative entries summing to at most $k$ give distinct differences at most $p_k^k\le n/2$. Theorem~\ref{thm:connected-growing} therefore gives a graph of order $N_0=L_kB_kn$ with at least $(B_kn/2)\binom{2k}{k}$ edges.

To extend to order $N$, put $r=N-N_0$. If $r>0$, attach a path of $r$ new vertices to the first backbone endpoint of the first local copy. For a starting label $a$, use the construction on the final $N_0$ labels, beginning at $a+r$. The fixed attachment vertex receives the smallest odd integer in this interval. Assign the new path labels $a+r-1,a+r-2,\ldots,a$ in order away from that vertex. If $a+r$ is odd, the joining labels are consecutive; if it is even, they are odd and differ by two. All other new edges join consecutive labels. This proves uniform primality and connectivity at order $N$.

By the prime number theorem and $\log L_k=O(\log k)$,
\[
\log(2L_kB_kp_k^k)\sim2k\log k.
\]
Maximality bounds $N$ between the expressions for $k$ and $k+1$, so $k\sim\log N/(2\log\log N)$. Also $N_0/N\to1$, since $L_kB_k/N\le1/(2p_k^k)$. Stirling's formula yields
\[
\log\frac{\operatorname{ex}_{\rm UP}^{\rm conn}(N)}{N}
\ge \log\binom{2k}{k}-\log(2L_k)+\log(N_0/N)
=2k\log2-O(\log k).
\]
The claimed limit inferior follows.
\end{proof}

\subsection{Second-order optimization and stability of the prime support}

The leading coefficient in Theorem~\ref{thm:smooth-optimal} can be sharpened by optimizing the prime support directly in the Euler product. The Euler product and exponential tilting below are standard ingredients of the saddle-point method for smooth numbers (see Hildebrand--Tenenbaum~\cite{HildebrandTenenbaum1993}); here elementary concentration suffices on the logarithmic scale of interest. The optimization concerns the restricted graph constructions, not the unrestricted extremal functions.

For admissible $B$ write $M_B(N)$ for the expression maximized in Definition~\ref{def:restricted-extremal}, and put
\[
 M_{\rm c,sm}(N)=N-1+
 \max_{\substack{k\ge1\\2L_kB_k\le N}}
 B_k\sum_{d\in D_{B_k}(\lfloor N/(L_kB_k)\rfloor)}
 \left(\left\lfloor\frac{N}{L_kB_k}\right\rfloor-d\right).
\]
The latter is the maximum of the edge counts in Theorem~\ref{thm:connected-growing} padded with a path as in Theorem~\ref{thm:connected-asymptotic}. Thus $M_{\rm c,sm}(N)\le\operatorname{ex}_{\rm UP}^{\rm conn}(N)$ for all sufficiently large $N$.

\begin{theorem}[Second-order smooth-difference asymptotics]\label{thm:smooth-second-order}
As $N\to\infty$, put $L=\log N$, $\ell=\log L$ and $c=\log 2$. Both $F(N)=M(N)$ and $F(N)=M_{\rm c,sm}(N)$ satisfy
\[
 \log\frac{F(N)}N
 =c\frac{L}{\ell}
  +c(1+c)\frac{L}{\ell^2}
  +o\left(\frac{L}{\ell^2}\right).
\]
In both constructions it suffices, to this accuracy, to take $B=B_k$ with $k$ maximal subject to $\log B_k\le L/2$.
\end{theorem}
\begin{proof}
For $\sigma>0$ set
\[
 f(u)=-\log(e^u-1),\qquad
 Z_B(\sigma)=\prod_{p\mid B}(1-p^{-\sigma})^{-1}.
\]
The function $f$ is decreasing, with $f(c)=0$ and $f'(c)=-2$. If $Bn\le N$, Rankin's inequality gives
\[
 \frac{\varphi(B)}N\sum_{d\in D_B(n)}(n-d)
 \le \Psi_B(n)\le n^\sigma Z_B(\sigma).
\]
The same upper bound holds with $\varphi(B)$ replaced by $B$, so it also bounds the normalized additional edge count in the connected construction. Since $B$ is squarefree and $\log(nB)\le L$, the logarithm of either normalized edge contribution is at most
\begin{equation}\label{eq:sm-second-rankin}
 \sigma L+\sum_{p\mid B} f(\sigma\log p).
\end{equation}
Take $x=L/2$, $t=\log x$ and $\sigma_0=c/t$. The sum in~\eqref{eq:sm-second-rankin} is bounded above by the sum of all its positive terms, so a uniform upper bound is
\begin{equation}\label{eq:smooth-second-dual}
 U_N=\sigma_0 L+\sum_{p\le x} f(\sigma_0\log p).
\end{equation}

We record the Euler-product evaluation for any real $x\to\infty$ with $t=\log x$ and $\sigma_0=c/t$. The prime number theorem and partial summation give
\[
 \sum_{p\le x}\log(x/p)
 =\int_2^x\frac{\pi(u)}u\,du\sim\frac{x}{t},
 \qquad
 \sum_{p\le x}\log^2(x/p)=O(x/t).
\]
For the second bound use $2\int_2^x\pi(u)\log(x/u)\,du/u$, splitting at $\sqrt{x}$; above $\sqrt{x}$ one has $\pi(u)/u\ll1/t$, while the lower integral is $O(\sqrt{x}\log x)$. For primes above $\sqrt{x}$ Taylor's theorem on $[c/2,c]$ gives
\[
 f(\sigma_0\log p)
 =2\sigma_0\log(x/p)+O\bigl(\sigma_0^2\log^2(x/p)\bigr).
\]
Primes at most $\sqrt{x}$ contribute $O(\sqrt{x}\log t)$ to the left sum, since $0\le f(\sigma_0\log p)\le -\log(\sigma_0\log2)$, and $O(\sqrt{x})$ to the sum of the linear terms. Hence
\begin{equation}\label{eq:sm-second-fsum}
 \sum_{p\le x} f(\sigma_0\log p)
 =(2c+o(1))\frac{x}{t^2}.
\end{equation}
In~\eqref{eq:smooth-second-dual}, $t=\ell-c$, so
\begin{equation}\label{eq:sm-second-upper}
 U_N=c\frac{L}{\ell}+c(1+c)\frac{L}{\ell^2}
       +o(L/\ell^2).
\end{equation}
This is an upper bound for $\log(M(N)/N)$. The normalized spanning-tree contribution in the connected case is at most one, so taking $\log(1+e^{U_N})=U_N+o(1)$ gives the same upper expansion for $M_{\rm c,sm}(N)$.

For the lower bound choose $k$ maximally with $\log B_k\le L/2$, and now let $x=p_k$, $t=\log x$, $B=B_k$ and $\sigma_0=c/t$. By maximality and the prime number theorem,
\[
 x\sim L/2,\qquad \vartheta(x)=\log B=L/2+O(\ell),
 \qquad t=\ell-c+o(1).
\]
Indeed the shortfall of $\vartheta(x)$ from $L/2$ is less than $\log p_{k+1}$, which is $O(\ell)$ by $p_{k+1}\sim p_k$ and $\vartheta(p_k)\sim p_k$. Use the overhead $R=1$ for the disconnected construction or $R=L_k$ for the connected construction. In both cases $\log R=O(\ell)$, the latter by the Jacobsthal bound used in Theorem~\ref{thm:connected-asymptotic}. Put $n=\lfloor N/(RB)\rfloor$ and $T=\log n$, so
\[
 T=L-\vartheta(x)-\log R+o(1)=\vartheta(x)+O(\ell).
\]
In particular $n$ tends to infinity. For brevity write
\[
 H(\sigma)=\sigma T+\log Z_B(\sigma),\quad
 \mu(\sigma)=\sum_{p\le x}\frac{\log p}{e^{\sigma\log p}-1},\quad
 V(\sigma)=\sum_{p\le x}
  \frac{(\log p)^2 e^{\sigma\log p}}{(e^{\sigma\log p}-1)^2}.
\]
Then $H'=T-\mu$ and $H''=-\mu'=V$. We have
\[
 \mu(\sigma_0)=\vartheta(x)+O(x/t),\qquad
 V(\sigma)\asymp xt\quad(\sigma_0/2\le\sigma\le2\sigma_0).
\]
For the first estimate, the factor $(e^u-1)^{-1}$ equals one at $u=c$ and has bounded derivative on $[c/2,c]$. Above $\sqrt{x}$ the discrepancy from $\log p$ is $O(\log(x/p))$ per prime. Below $\sqrt{x}$ the summands are bounded by $1/\sigma_0=O(t)$, so the discrepancy is $O(\sqrt{x}t)$. For the upper variance bound use $e^u/(e^u-1)^2\le1/u^2$, which follows from $2\sinh(u/2)\ge u$, and $\pi(x)\ll x/t$. For the lower bound, primes in $[x/2,x]$ each contribute $\gg t^2$ uniformly in the stated $\sigma$ range, and there are $\gg x/t$ such primes.

Let $a=L^{2/3}$. There is a unique $\sigma_*>0$ with $\mu(\sigma_*)=T-\log2-a$, because $\mu$ is continuous, strictly decreasing from infinity to zero, and the target is positive for large $N$. The estimates just proved, together with $a=o(x/t)$, imply $|\sigma_*-\sigma_0|=O(t^{-2})$: varying $\sigma$ by a sufficiently large constant times $t^{-2}$ to either side of $\sigma_0$ varies the mean by at least the discrepancy $O(x/t)$. Consequently Taylor's theorem for $H$ gives
\[
 H(\sigma_*)=H(\sigma_0)+O(x/t^3),
\]
since $H'(\sigma_0)=O(x/t)$ and the second derivative is $O(xt)$ on that interval.

Independently for each prime $p\le x$, select an exponent $E_p\ge0$ with geometric distribution
\[
 \Pr(E_p=j)=(1-p^{-\sigma_*})p^{-j\sigma_*}.
\]
The log of the product of the prime powers has mean $\mu(\sigma_*)$, variance $V(\sigma_*)$, and the probability of any particular product $d$ is $Z_B(\sigma_*)^{-1}d^{-\sigma_*}$ by unique factorization. Chebyshev's inequality shows that its logarithm belongs to $[T-\log2-2a,T-\log2]$ with probability $1-O(xt/a^2)=1-o(1)$. Denote by $Q$ the number of products in this band. Each has probability at most $Z_B(\sigma_*)^{-1}\exp[-\sigma_*(T-\log2-2a)]$. Thus
\[
 \log Q\ge H(\sigma_*)-\sigma_*(\log2+2a)+\log(1-o(1))
            =H(\sigma_0)-o(L/\ell^2).
\]
Here the equality in the error estimate uses $x/t^3=o(L/\ell^2)$ and $\sigma_*a=o(L/\ell^2)$. Every counted $d$ is at most $n/2$ and yields at least $n/2$ edges per layer. Consequently the disconnected count is at least $n\varphi(B)Q/2$, and the connected count is at least $nBQ/2$. As $nRB/N\to1$ and $\varphi(B)/B\ge1/(k+1)$, the logarithms of the prefactors after division by $N$ are bounded below by $-O(\ell)$ in both cases.

Finally,
\[
 H(\sigma_0)
 =\sigma_0(T+\vartheta(x))+\sum_{p\le x}f(\sigma_0\log p)
 =\frac{cL}{t}+(2c+o(1))\frac{x}{t^2}+O(1),
\]
by~\eqref{eq:sm-second-fsum} and $\sigma_0\log R=O(1)$. Using $x\sim L/2$ and $t=\ell-c+o(1)$, this has the same expansion~\eqref{eq:sm-second-upper}. The prefactor losses are $o(L/\ell^2)$. This proves both matching lower bounds.
\end{proof}

\begin{corollary}[Second-order stability of the prime support]\label{cor:sm-second-stability}
Suppose $B=B(N)$ is admissible for $M(N)$ and
\[
 \log M_B(N)\ge\log M(N)-o\left(\frac{\log N}{(\log\log N)^2}\right).
\]
Writing $L=\log N$, $S(B)=\{p:p\mid B\}$ and $P_x=\{p:p\le x\}$, we have
\[
 |S(B)\mathbin{\triangle}P_{L/2}|=o\left(\frac{L}{\log L}\right),
 \qquad \log B\sim\frac L2,
 \qquad \omega(B)\sim\frac{L}{2\log L}.
\]
The same conclusions hold for the prime supports of connected constructions whose edge counts satisfy the analogous second-order near-optimality condition relative to $M_{\rm c,sm}(N)$. In particular their terminal primes satisfy $p_k\sim L/2$.
\end{corollary}
\begin{proof}
Use the upper-bound choice $x=L/2$, $t=\log x$, $\sigma_0=c/t$ in~\eqref{eq:sm-second-rankin}--\eqref{eq:smooth-second-dual}. The deficit from the sum of all positive terms is precisely
\[
 D=\sum_{\substack{p\le x\\p\nmid B}} f(\sigma_0\log p)
    +\sum_{\substack{p>x\\p\mid B}} -f(\sigma_0\log p)\ge0.
\]
By Theorem~\ref{thm:smooth-second-order}, $U_N-\log(M_B(N)/N)=o(L/\ell^2)$ under the hypothesis; since the Rankin upper bound is $U_N-D$, this gives $D=o(L/\ell^2)$. The same argument works in the connected case using the additional edges only: subtracting $N-1$ changes the logarithm by $o(1)$ for a second-order near-optimal count, which grows faster than $N$.

Since $-f'(u)=1/(1-e^{-u})\ge1$, each discrepancy between $S(B)$ and $P_x$ contributes at least $\sigma_0|\log(p/x)|$. For each fixed $0<\varepsilon<1/2$, the number of discrepancies outside $[(1-\varepsilon)x,(1+\varepsilon)x]$ is therefore $o(L/\ell)$. By the prime number theorem the whole interval contains $(2\varepsilon+o(1))x/t$ primes. Letting $\varepsilon\downarrow0$ gives the asserted symmetric-difference estimate. Also
\[
 \sum_{\substack{p>x\\p\mid B}}\log(p/x)
 \le D/\sigma_0=o(L/\ell).
\]
The total logarithmic weight of omitted primes below $x$ is at most $t$ times their number, hence $o(L)$; the logarithmic weight of added primes above $x$ is at most $t$ times their number plus the last displayed sum, hence also $o(L)$. Thus $\log B=\vartheta(x)+o(L)\sim L/2$. The cardinality estimate follows from $\pi(x)\sim L/(2\ell)$. For the connected primorial support, the same cardinality estimate and $p_k\sim k\log k$ imply $p_k\sim L/2$.
\end{proof}

\subsection{Exact prime support for sufficiently large orders}
\label{sec:prime-exchange495}

The stability conclusion permits a small number of missing primes. We now eliminate every such omission for an optimizer of $M(N)$. The main issue is that exchanging a large prime for a smaller one decreases the proportion of reduced residues. To compensate for this loss we use the weight $n-d$ in the edge count.

\begin{lemma}[Mean smooth difference]\label{lem:mean-diff495}
Put $L=\log N$ and $\ell=\log L$. Suppose $2\mid B$ and at least $L/(5\ell)$ primes in $[L/4,L]$ divide $B$. For all sufficiently large $N$, uniformly for integers $2\le n\le N$,
\[
 \sum_{d\in D_B(n)}d\ \ge\ \frac{n}{66\ell}|D_B(n)|.
\]
\end{lemma}
\begin{proof}
Write $D=D_B(n)$, $A=\{d\in D:d<n/L\}$, and let $P$ consist of the indicated primes, with $k=|P|$. Set $\Omega_P(d)=\sum_{p\in P}v_p(d)$. Since $\log(L/4)\ge\ell/2$ for large $N$, we have $\Omega_P(d)\le2L/\ell$ on $D$. Map $(d,p)\in A\times P$ to $pd\in D$ with weight $v_p(d)+1$. For each $y\in D$ the total incoming weight is exactly
\[
 \sum_{\substack{p\in P,\ p\mid y\\y/p\in A}}v_p(y)\le\Omega_P(y),
\]
since each contributing prime determines its preimage $y/p$. Summing and then cancelling the terms indexed by $A$ gives
\[
 k|A|+\sum_{d\in A}\Omega_P(d)
 \le\sum_{y\in D}\Omega_P(y),\qquad
 k|A|\le (2L/\ell)|D\setminus A|.
\]
Thus $|D\setminus A|\ge |D|/11$. Group $D$ by odd part. Each group contains at most $1+\ell/\log 2\le3\ell$ elements in $[n/L,n)$, and its largest element is at least $n/2$ since doubling is allowed. At least $|D|/(33\ell)$ groups meet this interval. Summing their largest elements proves the bound, including when $A$ is empty.
\end{proof}

\begin{theorem}[Eventual primorial optimality and separation]\label{thm:prime-exchange495}
For all sufficiently large $N$, every admissible nonprimorial $B$ satisfies
\[
 M_B(N)\le \left(1-\frac{1}{500\log N\log\log N}\right)M(N).
\]
In particular every maximizing support is an initial segment of the primes, and
\[
 M(N)=\max_{k:\,k\ge1,\ 2B_k\le N} M_{B_k}(N).
\]
\end{theorem}
\begin{proof}
Suppose the inequality fails along a sequence $N\to\infty$. Use $L,\ell$ as in Lemma~\ref{lem:mean-diff495}. The logarithmic deficit is $O(1/(L\ell))$, so Corollary~\ref{cor:sm-second-stability} applies. We have $\log B\sim L/2$ and $n=\lfloor N/B\rfloor=N^{1/2+o(1)}$. The prime number theorem gives $(1/4+o(1))L/\ell$ primes in $[L/4,L/2]$, of which only $o(L/\ell)$ can be missing. Hence at least $L/(5\ell)$ primes in that interval divide $B$.

Let $p$ be the least prime missing from $B$ and $q$ its largest prime factor. By nonprimoriality $p<q$, and $q\ge L/4$. Also $p\le L$ eventually, since otherwise $\log B\ge\vartheta(L)\sim L$. Put
\[
 B'=Bp/q,\qquad r=q/p,\qquad \beta=1-1/r,\qquad n'=\lfloor N/B'\rfloor.
\]
This squarefree competitor is admissible and
\[
 n'\ge rn-1,\qquad
 \frac{r\varphi(B')}{\varphi(B)}
 =\frac{1-1/p}{1-1/q}
 =\left(1+\frac{\beta}{p-1}\right)^{-1}.
\]

\emph{Small missing prime.} If $p\le\ell^2$, then $2p^6\le q$ eventually. For each $d=q^a u\in D_B(n)$ with $q\nmid u$ take the six images
\[
 u p^{6a+s},\qquad 0\le s<6.
\]
Their $p$-adic valuations recover both $a$ and $s$, since $p\nmid u$. Thus all images are distinct. Each is supported on $B'$ and is at most $p^5d\le rd/2$. Its contribution before multiplication by $\varphi(B')$ is at least $rn/2-1>0$. Since the old weight is at most $n$, we obtain
\[
 \frac{M_{B'}(N)}{M_B(N)}
 \ge 6\,\frac{r\varphi(B')}{\varphi(B)}
       \left(\frac12-\frac1{rn}\right)
 \ge \frac32-\frac3{rn}.
\]

\emph{Large missing prime.} If $p>\ell^2$, then $2\mid B$. Write $D=D_B(n)$ and $W=\sum_{d\in D}(n-d)$. Replace $q^a u$ by $p^a u$ with $q\nmid u$. The map is injective and each image $d'$ satisfies $d'\le d<n\le n'$. Hence
\[
 \frac{n'-d'}r\ge n-d+\beta d-\frac1r.
\]
The rounding loss satisfies $1/r=\beta p/(q-p)\le\beta L$. Since $n\ge200L\ell$ eventually and $W\le n|D|$, Lemma~\ref{lem:mean-diff495} gives
\[
 \sum_{d\in D}\left(\beta d-\frac1r\right)
 \ge \beta|D|\left(\frac{n}{66\ell}-L\right)
 \ge\frac{\beta W}{200\ell}.
\]
Consequently
\[
 \frac{M_{B'}(N)}{M_B(N)}
 \ge\frac{1+\beta/(200\ell)}{1+\beta/(p-1)}
 \ge 1+\frac{\beta}{220\ell}
 \ge 1+\frac{1}{440L\ell}.
\]
Indeed $1/(p-1)=o(1/\ell)$ uniformly here and $\beta\ge1/(p+1)\ge1/(2L)$.

Both cases give an improvement factor at least $1+1/(440L\ell)$ eventually. With $t=L\ell$,
\[
 \left(1+\frac1{440t}\right)\left(1-\frac1{500t}\right)-1
 =\frac{60t-1}{220000t^2}>0
\]
for all sufficiently large $N$. This contradicts $M_{B'}(N)\le M(N)$.
\end{proof}

The theorem concerns the restricted function of Definition~\ref{def:restricted-extremal}. It does not select a unique optimal $k$ or give an explicit threshold. The connected family already uses primorials by definition.

The factor $1/500$ can be improved by weighting each prime according to its logarithm and summing all the large terms of each doubling chain.

\begin{theorem}[Logarithmically weighted separation]\label{thm:weighted-separation496}
Let $H_{\rm sm}(N)$ denote the largest $M_B(N)$ over admissible nonprimorial $B$, with value zero if the family is empty. Write $L=\log N$ and $\ell=\log L$. Then
\[
 \boxed{\displaystyle\liminf_{N\to\infty} L\ell
 \left(1-\frac{H_{\rm sm}(N)}{M(N)}\right)\ge 2\log 2.}
\]
\end{theorem}
\begin{proof}
It suffices to consider any subsequence on which the scaled deficit is bounded. Choose $B$ attaining $H_{\rm sm}(N)$ there. Since the logarithmic deficit is $O(1/(L\ell))$, Corollary~\ref{cor:sm-second-stability} gives $\log B\sim\log n\sim L/2$ and only $o(L/\ell)$ missing primes up to $L/2$.

Use the exchange notation of Theorem~\ref{thm:prime-exchange495}. If $p\le\ell^2$ infinitely often, the six images give $M(N)/H_{\rm sm}(N)\ge3/2-o(1)$ on that subsequence, a contradiction. Thus $p>\ell^2$ eventually. Since all primes below $p$ divide $B$, the prime number theorem and $\vartheta(p)-\log p\le\log B$ imply $p\le(1/2+o(1))L$. Both $p$ and $q$ are odd, so
\[
 \beta=1-p/q\ge 2/(p+2)\ge(4-o(1))/L.
\]

Set $D=D_B(n)$, $A=\{d\in D:d<n/L\}$, $P=\{s:s\text{ prime},\ s\mid B,\ s\le L\}$ and $K=\sum_{s\in P}\log s$. The missing primes up to $L/2$ have total logarithmic weight $o(L)$, whence
$\vartheta(L/2)-o(L)\le K\le\log B$ and $K\sim L/2$.
Give $(d,s)\in A\times P$ weight $(v_s(d)+1)\log s$ and map it to $sd$. The cancellation in Lemma~\ref{lem:mean-diff495} now yields
\[
 K|A|\le\sum_{y\in D\setminus A}\sum_{s\in P}v_s(y)\log s
 \le(\log n)|D\setminus A|.
\]
Thus $|D\setminus A|\ge K|D|/(K+\log n)=(1/2+o(1))|D|$.

Since $2\mid B$, each doubling chain meeting $[n/L,n)$ ends at a term at least $n/2$. Its $h$ terms in this interval sum to at least $n(1-2^{-h})$, with $1\le h\le J=\lceil1+\ell/\log 2\rceil$. The average of $2^{-1},\ldots,2^{-h}$ decreases with $h$. Summing over chains gives
\[
 \sum_{d\in D}d\ge n|D\setminus A|\frac{1-2^{-J}}{J}
 \ge\left(\frac{\log 2}{2}-o(1)\right)\frac{n|D|}{\ell}.
\]
With $W=\sum_{d\in D}(n-d)\le n|D|$, the single-image exchange gives
\[
 \frac{M(N)}{H_{\rm sm}(N)}
 \ge\frac{1+(\beta\sum_{d\in D}d-|D|/r)/W}{1+\beta/(p-1)}
 \ge 1+\left(\frac{\log 2}{2}-o(1)\right)\frac{\beta}{\ell}.
\]
Indeed $1/r\le\beta L=o(\beta n/\ell)$, so the numerator correction is positive before using the upper bound on $W$, and $\beta/(p-1)=o(\beta/\ell)$. Substituting the lower bound for $\beta$ and taking reciprocals proves the claim.
\end{proof}

\paragraph{Finite comparison.}
For every $4\le N\le10^6$ the best primorial value strictly exceeds every nonprimorial value, with zero used for an empty competing family. The program \texttt{anc/primorial495/check.py} enumerates $303{,}957$ squarefree supports $2\le B\le500{,}000$. For each $B$ it lists the smooth differences below $\lfloor10^6/B\rfloor$ by adjoining successive prime powers. At each event $N=Bn$ with $n\ge2$ it evaluates $\varphi(B)(nj-s)$, where $j$ counts the differences below $n$ and $s$ is their sum. Each support's value increases at its events and is constant in between, so separate running maxima over the two classes suffice. There are $7{,}577{,}760$ events. At $10^6$ the maxima are $50{,}496{,}776$ and $42{,}668{,}628$, respectively. The independent sieve and the radical test in \texttt{anc/primorial496/third.cpp} agree with the prime-power enumeration on both class maxima at every order tested. The latter test uses $d\in D_B(n)$ exactly when $1\le d<n$ and $\operatorname{rad}(d)\mid B$, where $\operatorname{rad}(d)$ is the product of its distinct prime divisors. The largest observed ratio $H_{\rm sm}(N)/M(N)$ is $6/7$, first attained at $N=15$ with scores $12$ and $14$. The strict comparison excludes ties between the two classes but does not establish uniqueness within a class.

\chapter{Extremal densities of uniformly prime graphs}\label{nav:chap:dense-extremal}

Theorem~\ref{thm:upg-density-transfer} transfers the interval coefficients with an absolute error bound uniform in the number of colors or the forbidden clique size. Its consequences include the exact limiting densities in Corollary~\ref{cor:actual-upg-density} and the enumeration laws in Corollary~\ref{cor:upg-enumeration-exact}, proved in Section~\ref{nav:sec:actual-density}. The first four sections construct explicit dense cores by prime separation and small-prime patterns. Sections~\ref{nav:sec:interval-turan}--\ref{nav:sec:five-clique-extremum} determine or bound the extremal densities of interval coprimality graphs. Those interval results give the necessary upper bounds; the final multiscale transfer establishes the corresponding uniformly prime extremal coefficients.

\section{Near-quadratic extremal growth by prime separation}\label{nav:sec:elementary-separation}
\label{sec:prime-separation}

\begin{theorem}\label{thm:near-quadratic}
There is an absolute constant $c>0$ such that, for every sufficiently
large integer $N$, the graph $K_{t,t}\sqcup (N-2t)K_1$ is uniformly prime,
where $t=\lfloor cN/(\log N)^{4\log 2}\rfloor$.
\end{theorem}

\begin{proof}
Fix an arbitrary interval $I$ of $N$ consecutive positive integers.
For $x\in I$, write $\omega_N(x)$ for the number of primes $p<N$
dividing $x$. If $m_p$ counts multiples of $p$ in $I$, then
$m_p\le N/p+1$. The classical estimate for the sum of reciprocals of
primes gives
\[
\sum_{x\in I}\omega_N(x)=\sum_{p<N}m_p
\le N(\log\log N+O(1)).
\]
All error terms below are independent of the starting integer.
Let $\mathcal C$ be the set of unordered coprime pairs of distinct
labels in $I$, and put $Q=|\mathcal C|$. Every noncoprime pair shares
a prime smaller than $N$, so
\[
Q\ge \binom N2-\sum_{p<N}\binom{m_p}{2}
\ge \frac{N^2}{2}\left(1-\sum_p p^{-2}\right)
-O(N\log\log N).
\]
For completeness, $\sum_p p^{-2}<1/2$: the sum is bounded above by
$1/4+\sum_{j\ge1}(2j+1)^{-2}=\pi^2/8-3/4<1/2$.
Thus $Q\ge N^2/4$ for all sufficiently large $N$.
For $\{x,y\}\in\mathcal C$ put $w(x,y)=\omega_N(x)+\omega_N(y)$.
Counting incidences gives
\[
\sum_{\{x,y\}\in\mathcal C}w(x,y)
\le N\sum_{x\in I}\omega_N(x),
\qquad
\frac1Q\sum_{\{x,y\}\in\mathcal C}w(x,y)
\le4\log\log N+O(1).
\]
Independently color each prime below $N$ red or blue with equal
probability. Let $X$ consist of labels whose relevant prime divisors
are all red, and $Y$ of those whose relevant prime divisors are all
blue. Labels with no relevant prime divisors belong to both sets.
Every distinct cross pair is coprime, since a common prime divisor
would be smaller than $N$ and would have both colors.
For each unordered coprime pair, orient it by increasing label.
The probability that its first label belongs to $X$ and its second
belongs to $Y$ is $2^{-w(x,y)}$, since their prime-divisor sets are
disjoint. By linearity of expectation and Jensen's inequality for
the convex function $u\mapsto 2^{-u}$, the expected number of such
oriented cross pairs is at least
\[
\sum_{\{x,y\}\in\mathcal C}2^{-w(x,y)}
\ge Q\,2^{-Q^{-1}\sum_{\mathcal C}w(x,y)}
\ge c_1 N^2(\log N)^{-4\log 2}
\]
for an absolute constant $c_1>0$. Some coloring therefore satisfies
$|X||Y|\ge c_1N^2(\log N)^{-4\log 2}$. As each set has size at most
$N$, both have size at least $c_1N(\log N)^{-4\log 2}$.
Choose $c\le c_1/2$. Select $t$ elements of $X$, then $t$ elements
of $Y$ outside the first selection; this is possible since each set
has at least $2t$ elements. The resulting disjoint sets label the
parts of $K_{t,t}$, and the remaining labels go to isolated vertices.
The graph depends only on $N$, whereas the coloring may depend on
$I$. Since $I$ was arbitrary, the graph is uniformly prime.
The resulting graph has exactly $t^2$ edges.
\end{proof}

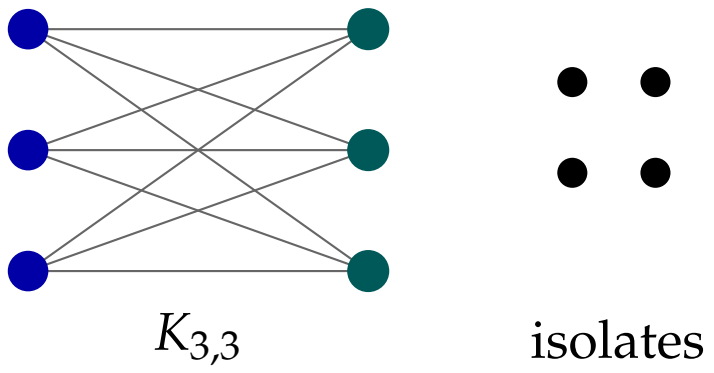
\begin{figure}[!htbp]
\centering
\begin{tikzpicture}[x=1cm,y=1cm,font=\small,dot/.style={circle,fill=black,inner sep=2pt},core/.style={circle,fill=blue!65!black,inner sep=2.7pt},leaf/.style={circle,fill=black!65,inner sep=1.8pt},term/.style={circle,fill=teal!70!black,inner sep=2.8pt},num/.style={circle,draw,fill=white,inner sep=1.5pt,minimum size=5.5mm},numblue/.style={num,draw=blue!70!black,fill=blue!9},numred/.style={num,draw=red!65!black,fill=red!8},boxnode/.style={rectangle,rounded corners=2pt,draw,fill=white,inner sep=3pt},blue/.style={blue!65!black,semithick},light/.style={black!60},red/.style={red!65!black,semithick}]
\coordinate (l0) at (0.000,1.000);
\coordinate (r0) at (2.250,1.000);
\coordinate (l1) at (0.000,0.200);
\coordinate (r1) at (2.250,0.200);
\coordinate (l2) at (0.000,-0.600);
\coordinate (r2) at (2.250,-0.600);
\coordinate (i0) at (3.600,0.650);
\coordinate (i1) at (4.150,0.650);
\coordinate (i2) at (3.600,0.050);
\coordinate (i3) at (4.150,0.050);
\draw[light] (l0)--(r0);
\draw[light] (l0)--(r1);
\draw[light] (l0)--(r2);
\draw[light] (l1)--(r0);
\draw[light] (l1)--(r1);
\draw[light] (l1)--(r2);
\draw[light] (l2)--(r0);
\draw[light] (l2)--(r1);
\draw[light] (l2)--(r2);
\node[core] at (l0) {};
\node[term] at (r0) {};
\node[core] at (l1) {};
\node[term] at (r1) {};
\node[core] at (l2) {};
\node[term] at (r2) {};
\node[dot] at (i0) {};
\node[dot] at (i1) {};
\node[dot] at (i2) {};
\node[dot] at (i3) {};
\node at (1.125,-1.050) {$K_{3,3}$};
\node at (3.900,-1.050) {isolates};
\end{tikzpicture}
\caption[Biclique with isolated vertices]{A representative graph $K_{3,3}\sqcup4K_1$ of the form used in Theorem~\ref{thm:near-quadratic}; the two parts are independent, with all cross edges and no edges incident with the isolated vertices.}
\label{fig:biclique-with-isolates}
\end{figure}

\begin{remark}
Theorem~\ref{thm:near-quadratic} illustrates an elementary prime-coloring construction. The next section obtains balanced induced multipartite cores in connected hosts.
\end{remark}

\section{Connected multipartite cores and near-quadratic growth}\label{nav:sec:dense-cores}
\label{sec:sharp-multipartite}
The interval theorem (Theorem~\ref{thm:sharp-multipartite}) determines the sharp order of balanced multipartite cores. We now use the simultaneous prime separation of Lemma~\ref{lem:sharp-separation} to realize such cores in connected uniformly prime graphs, and then retain progressively more small-prime patterns to increase the total edge count.

\begin{theorem}[Connected multipartite-core construction]\label{thm:connected-near-quadratic}
For every fixed $r\ge2$, all sufficiently large integers $N$ admit a connected uniformly prime graph $G$ of order $N$ containing an induced complete $r$-partite graph with all parts of size
\[
 t\asymp_r\frac{N}{(\log N)^{1-1/r}}.
\]
The graph can be chosen with exactly $\binom r2t^2+N-rt$ edges.
\end{theorem}
\begin{proof}
We first record the common two-corona assembly used in this section. Let $N$ be even, let $K$ be a connected graph of order $k$ with a distinguished vertex $v$, and choose a power of two $L\in[N/4,N/2]$. Put $q=L/2$ and $s=(N-L)/2-(k-1)$, assuming $s\ge1$. Suppose that in every interval of order $N$ split into blocks of lengths $L,N-L$, the vertices of $K$ can receive distinct labels congruent to $1$ modulo four, with coprime edge labels, $v$ in the first block and all other vertices in the second, avoiding the first two positions of each block. It suffices equivalently to avoid the first consecutive pair of each block.

Identify $v$ with the last backbone vertex of the path corona $P_q\circ K_1$, attach one leaf to each other vertex of $K$, and join the first backbone vertex of a second corona $P_s\circ K_1$ to the first backbone vertex of the first. This fixed host has $L+2(k-1)+2s=N$ vertices, is connected, contains $K$ induced and has $|E(K)|+N-k$ edges. All additional edges form trees attached individually to the core, so bipartiteness is preserved if $K$ is bipartite.

Partition the two label blocks into consecutive odd--even pairs. In the first block use Lemma~\ref{lem:flexible-endpoint} to order odd labels along the first corona, beginning with the smallest odd label and ending with the chosen label of $v$; put the even partners on leaves. In the second block give each remaining core vertex its even partner as a leaf and remove these $k-1$ pairs. Since all selected labels are $1\pmod4$, removed pairs are nonconsecutive and the first pair remains. Assign remaining odd labels increasingly along the second corona and even partners to its leaves. Every backbone difference is two or four between odd labels; every pendant difference is one. The first backbone labels of the two coronas are odd and differ by the power of two $L$. Thus the joining edge is coprime, and every label is used exactly once. This proves uniform primality of the fixed host. For an odd target order, use the even construction of order $N-1$ on the last $N-1$ labels and adjoin one leaf at the first backbone vertex of the first corona with the first label. The neighbor receives the smallest odd label in the final interval, so the joining difference is one, or two with odd endpoints. The core and bipartiteness are preserved.

Now take $K$ to be the balanced complete $r$-partite graph with part size $t=\lfloor c_rN/(\log N)^{1-1/r}\rfloor$, where $c_r>0$ is sufficiently small, and distinguish $v$ in its first part. Then $k=rt=o(N)$. Apply Lemma~\ref{lem:sharp-separation} to the two label blocks with $\kappa=1/4$. Select an eligible color-one label in the first block outside its first pair for $v$. From the second block outside its first pair select $t-1$ labels of color one and $t$ of each remaining color. This is possible by greedy selection: each color has at least $rt+2$ eligible labels for small enough $c_r$. All selected labels are odd and $1\pmod4$; cross-part pairs are coprime by Theorem~\ref{thm:sharp-multipartite}. The common assembly gives the host with exactly $\binom r2t^2+N-rt$ edges. The odd-order extension uses the even-order core at $N-1$, which has the same asserted asymptotic size of $t$.
\end{proof}

\begin{figure}[!htbp]
\centering
\begin{tikzpicture}[x=1cm,y=1cm,font=\small,dot/.style={circle,fill=black,inner sep=2pt},core/.style={circle,fill=blue!65!black,inner sep=2.7pt},leaf/.style={circle,fill=black!65,inner sep=1.8pt},term/.style={circle,fill=teal!70!black,inner sep=2.8pt},num/.style={circle,draw,fill=white,inner sep=1.5pt,minimum size=5.5mm},numblue/.style={num,draw=blue!70!black,fill=blue!9},numred/.style={num,draw=red!65!black,fill=red!8},boxnode/.style={rectangle,rounded corners=2pt,draw,fill=white,inner sep=3pt},blue/.style={blue!65!black,semithick},light/.style={black!60},red/.style={red!65!black,semithick}]
\coordinate (z0) at (0.000,1.000);
\coordinate (z1) at (0.900,1.000);
\coordinate (z2) at (1.800,1.000);
\coordinate (zl0) at (0.000,1.700);
\coordinate (zl1) at (0.900,1.700);
\coordinate (zl2) at (1.800,1.700);
\coordinate (b) at (3.000,2.000);
\coordinate (bf0) at (3.000,2.650);
\coordinate (c) at (4.300,1.000);
\coordinate (cf0) at (4.950,1.000);
\coordinate (d) at (3.000,0.000);
\coordinate (df0) at (3.000,-0.650);
\coordinate (rest0) at (0.000,-0.800);
\coordinate (rest1) at (0.900,-0.800);
\coordinate (rest2) at (1.800,-0.800);
\coordinate (restl0) at (0.000,-1.450);
\coordinate (restl1) at (0.900,-1.450);
\coordinate (restl2) at (1.800,-1.450);
\draw (z0)--(z1);
\draw (z1)--(z2);
\draw[light] (z0)--(zl0);
\draw[light] (z1)--(zl1);
\draw[light] (z2)--(zl2);
\draw[light] (b)--(bf0);
\draw[light] (c)--(cf0);
\draw[light] (d)--(df0);
\draw[blue] (z2)--(b);
\draw[blue] (c)--(b);
\draw[blue] (z2)--(d);
\draw[blue] (c)--(d);
\draw (rest0)--(rest1);
\draw (rest1)--(rest2);
\draw[light] (rest0)--(restl0);
\draw[light] (rest1)--(restl1);
\draw[light] (rest2)--(restl2);
\draw[red] (z0)--(rest0);
\node[dot] at (z0) {};
\node[dot] at (z1) {};
\node[core] at (z2) {};
\node[leaf] at (zl0) {};
\node[leaf] at (zl1) {};
\node[leaf] at (zl2) {};
\node[term] at (b) {};
\node[leaf] at (bf0) {};
\node[core] at (c) {};
\node[leaf] at (cf0) {};
\node[term] at (d) {};
\node[leaf] at (df0) {};
\node[dot] at (rest0) {};
\node[dot] at (rest1) {};
\node[dot] at (rest2) {};
\node[leaf] at (restl0) {};
\node[leaf] at (restl1) {};
\node[leaf] at (restl2) {};
\node at (1.000,-1.800) {second corona};
\end{tikzpicture}
\caption[Connected multipartite host]{Structure of a connected multipartite host with core $K_{2,2}$. The distinguished core vertex lies at the end of the first corona backbone (not at a leaf as in Figure~\ref{fig:concentrated-root-host}); every other core vertex has a pendant leaf, and a second corona meets the first at their initial endpoints.}
\label{fig:multipartite-connected-host}
\end{figure}
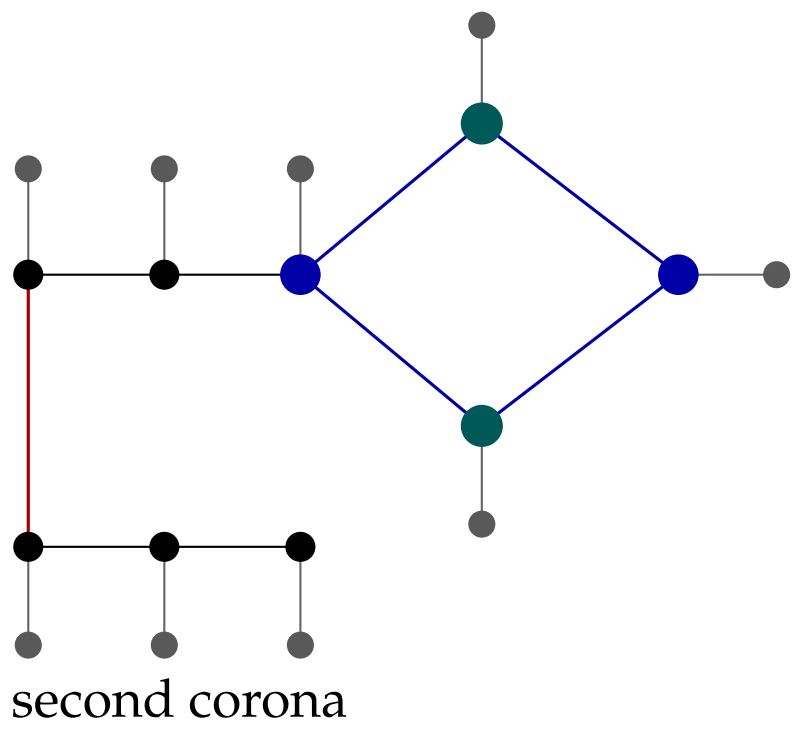

\begin{corollary}\label{cor:sharp-up-biclique}
The maximum number of edges in a complete bipartite subgraph of any uniformly prime graph of order $N$ is $\Theta(N^2/\log N)$, where the maximum ranges over all such uniformly prime graphs. The same order is attained when the maximum is restricted to connected uniformly prime graphs.
\end{corollary}
\begin{proof}
Apply the product bound of Theorem~\ref{thm:sharp-multipartite} with $r=2$ to the labels on the two parts in any prime labeling. Theorem~\ref{thm:connected-near-quadratic} attains the matching lower bound with a connected graph.
\end{proof}

\begin{corollary}[Unbalanced induced bicliques in connected hosts]\label{cor:connected-biclique-profile}
For $N$ sufficiently large and a positive integer $a\le c_0N$, where $c_0>0$ is an absolute constant, let $B_N(a)$ be the largest $b$ for which a connected uniformly prime graph of order $N$ contains an induced $K_{a,b}$. Then, uniformly in $a$,
\[
 B_N(a)\asymp\min\left\{N,\frac{N^2}{a\log N}\right\}.
\]
The lower bound can be realized by a host obtained from $K_{a,b}$ by attaching trees, with every original vertex increasing its degree by one.
\end{corollary}
\begin{proof}
The upper bound follows from Theorem~\ref{thm:sharp-multipartite} and the order restriction. For the lower bound take
$b=\lfloor c_1\min\{N,N^2/(a\log N)\}\rfloor$ for an absolute sufficiently small $c_1>0$. Since $a\le c_0N$, the quantity inside the floor tends uniformly to infinity with $N$. We have $a+b\le(c_0+c_1)N$ and $ab\le c_1N^2/\log N$. Thus the two-color threshold in Theorem~\ref{thm:unbalanced-extension} is at most
$C(c_0+c_1+\sqrt{2c_1})N$ for sufficiently large $N$. Choosing $c_0,c_1$ small enough makes this at most $N$, so the construction in that theorem yields the claimed host of exactly order $N$.
\end{proof}

The same construction gives unbalanced induced multipartite cores: if the prescribed part sizes satisfy the loss-free hypothesis of Theorem~\ref{thm:unbalanced-extension} and $\mathcal H\le cN$ for a sufficiently small constant $c$, there is a connected uniformly prime host of order $N$ with exactly $\sum_{i<j}n_i n_j+N-n$ edges and the prescribed induced core. The exceptional-root criterion in Corollary~\ref{cor:hybrid-multipartite} gives the same conclusion for the additional profiles covered there. These observations connect the multipartite interval estimates with the connected extremal construction; the subset-product obstruction still supplies the corresponding lower host-order constraint.

The bipartite-core extremal order is thus determined, and the total edge extremal order will be settled by the multiscale construction in Theorem~\ref{thm:upg-density-transfer}. In particular, the upper bound on the product of the two part sizes does not give an upper bound of the same order on the total number of edges of arbitrary uniformly prime graphs.

\section{Small-prime divisor patterns and stronger extremal bounds}\label{nav:sec:typed-cores}
The complete-bipartite-core construction separates the prime divisors of the two parts. To obtain more edges, we now retain the small-prime divisibility patterns and separate only the larger primes. The resulting bipartite core need not be complete: a pair of types is adjacent when their small prime supports are disjoint. It is important that the same core can be realized in every starting interval.

\begin{definition}[Exact small-prime divisor patterns]\label{def:exact-pattern}
For a cutoff $R\ge2$, the exact odd-prime pattern of an integer $x$ is the set $\{p\le R:p\text{ odd prime},\ p\mid x\}$. It can be encoded by the squarefree product $d$ of those primes, with the empty pattern encoded by $d=1$. The types used in the next lemma are restricted to $d\le R$, rather than all possible products of odd primes at most $R$.
\end{definition}

\begin{lemma}[Simultaneous selection with small-prime patterns]\label{lem:typed-prime-separation}
Fix a positive integer $h$ and a constant $\kappa>0$. For sufficiently large $N$, put
\[
 R=(\log N)^{1/4},\qquad
 \mathcal D_R=\{d\le R:d\text{ is odd and squarefree}\}.
\]
Here $1\in\mathcal D_R$. Let $I$ be an interval of $N$ consecutive positive integers, and let $I_1,\ldots,I_h$ be subintervals of length at least $\kappa N$. There is a two-coloring of the primes $R<p<N$ such that for every $i$, $d\in\mathcal D_R$ and $j\in\{1,2\}$, at least
\[
 c_{\kappa,h}\frac{N}{d\sqrt{\log R\,\log N}}
 \tag{\ref{lem:typed-prime-separation}a}\label{eq:typed-sep-count}
\]
labels $x\in I_i$ have all of the following properties:
\begin{enumerate}
\item $x\equiv1\pmod4$;
\item for each odd prime $p\le R$, one has $p\mid x$ if and only if $p\mid d$;
\item every prime $R<p<N$ dividing $x$ has color $j$.
\end{enumerate}
The constant is independent of $N$ and the starting integer.
\end{lemma}
\begin{proof}
Put $Z=(\log N)^4$. Color the primes $R<p\le Z$ alternately in increasing order, and color the primes $Z<p<N$ independently and uniformly. For a given color $j$ and type $d$, let $V_{j,d}(u)$ be the product of $1-1/p$ over odd primes $p\le u$ with $p\nmid d$ that are either at most $R$ or greater than $R$ and of color different from $j$. For $R\le u<N$,
\[
 \mathbb E V_{j,d}(u)
 \asymp\frac{d}{\varphi(d)}
       \frac{1}{\sqrt{\log R\,\log(2u)}}.
 \tag{\ref{lem:typed-prime-separation}b}\label{eq:typed-sieve-product}
\]
Indeed, Mertens' theorem gives
\[
 \prod_{\substack{p\le R,\ p\text{ odd}\\p\nmid d}}(1-1/p)
 \asymp \frac{d}{\varphi(d)\log R}.
\]
For primes exceeding $R$ and at most $\min(u,Z)$, the sums of reciprocals in the two alternating classes differ by at most the first reciprocal. Since the sum of the squares of prime reciprocals is bounded, the product in either class is comparable to the square root of the product over the full range. For $Z<p\le u$ the expected factors are $1-1/(2p)$, whose product is also comparable to the square root of the corresponding full prime product. All primes in these two latter ranges are greater than $d$. Mertens' estimate for the combined ranges proves~\eqref{eq:typed-sieve-product}. All comparison constants are uniform in $d,j,u$.

Fix $i,d,j$. The labels $x\in I_i$ with $x\equiv1\pmod4$ and $d\mid x$ form an arithmetic progression $A$ of common difference $4d$, with
\[
 M=|A|=\frac{|I_i|}{4d}+O(1)\asymp_\kappa \frac{N}{d}.
\]
Write $Y=M^\delta$, where $\delta$ is the absolute constant of Lemma~\ref{lem:uniform-interval-sieve}. For large $N$, $Y>Z$ uniformly in $d$. For $x\in A$ let $w(x)$ be the probability that $x$ avoids every odd prime at most $R$ not dividing $d$ and every prime in $(R,Y]$ of color different from $j$. Conditioning on the colors through $Y$ and applying the uniform interval sieve (all the sieving primes are coprime to $4d$), we obtain
\[
 W:=\sum_{x\in A}w(x)
 \asymp_\kappa \frac{M d/\varphi(d)}
                   {\sqrt{\log R\,\log N}},
 \tag{\ref{lem:typed-prime-separation}c}\label{eq:typed-weight}
\]
since $\log M\asymp\log N$.

For a prime $p$ with $Y<p<N$, put $W_p=\sum_{x\in A,\ p\mid x}w(x)$. The quotients $x/p$ of the multiples of $p$ in $A$ form an arithmetic progression of common difference $4d$, with $m_p=M/p+O(1)$ terms. Since $p>Y>R$, division by $p$ changes none of the divisibility conditions at primes at most $Y$. If $p\le M/(2R^{1/\delta})$, then $m_p\ge R^{1/\delta}$ for sufficiently large $N$, and $m_p\asymp M/p$. Ignore the restrictions for primes greater than $m_p^\delta\le Y$, and apply the sieve upper bound and~\eqref{eq:typed-sieve-product}. This gives
\[
 W_p\ll \frac{M d/\varphi(d)}{p\sqrt{\log R\,\log(2M/p)}}.
 \tag{\ref{lem:typed-prime-separation}d}\label{eq:typed-multiples}
\]
The prime sum
\[
 \sum_{M^\delta<p<M}\frac{1}{p\sqrt{\log(2M/p)}}
 \ll_\delta \frac{1}{\sqrt{\log M}}
 \tag{\ref{lem:typed-prime-separation}e}\label{eq:typed-prime-sum}
\]
follows by partial summation with $\pi(t)\ll t/\log t$. In detail,
$f(t)=1/(t\sqrt{\log(2M/t)})$ is positive and decreasing for $t\le M$, and $-f'(t)\le f(t)/t$. The endpoint term is $O(1/\log M)$ and the integral is bounded by a constant times
\[
 \frac{1}{\delta\log M}
 \int_{M^\delta}^{M}\frac{dt}{t\sqrt{\log(2M/t)}}
 \ll_\delta \frac1{\sqrt{\log M}}.
\]
Together with~\eqref{eq:typed-multiples}, this bounds the sum of $W_p$ in the range $Y<p\le M/(2R^{1/\delta})$ by $O_\kappa(W)$.

For $M/(2R^{1/\delta})<p<N$, we use $W_p\le m_p\le M/p+1$. Put $T=M/(2R^{1/\delta})$. Since $M\gg_\kappa N/R$, one has $T\gg_\kappa N/R^{1+1/\delta}$, hence $\log T=\log N-O_\kappa(\log\log N)$. By partial summation and the Chebyshev upper bound,
\[
 \sum_{T<p<N}\frac1p
 \ll \frac1{\log N}+\int_T^N\frac{dt}{t\log t}
 \ll_{\kappa,\delta}\frac{\log\log N}{\log N}.
\]
Consequently
\[
 \sum_{T<p<N}W_p
 \ll_{\kappa,\delta} M\frac{\log\log N}{\log N}
                     +\frac{N}{\log N}
 =o_\kappa\left(\frac{M}{\sqrt{\log R\,\log N}}\right).
 \tag{\ref{lem:typed-prime-separation}f}\label{eq:typed-large-tail}
\]
For the last equality, the two ratios to the expression on the right are bounded respectively by
\[
 O\left(\frac{(\log\log N)^{3/2}}{\sqrt{\log N}}\right)
 \quad\text{and}\quad
 O_\kappa\left(\frac{R\sqrt{\log R}}{\sqrt{\log N}}\right).
\]
Both tend to zero by the choice of $R$. This treatment of the tail keeps the estimate uniform even when the starting integer is arbitrarily large.

Let $b(x)$ be the number of distinct prime divisors of $x$ in $(Y,N)$. We have shown
\[
 \sum_{x\in A}w(x)b(x)=\sum_{Y<p<N}W_p\ll_{\kappa} W.
\]
Let $X_{i,d,j}$ be the number of labels satisfying all the conditions in the lemma. The independence of the colors above $Y$ gives
\[
 \mathbb E X_{i,d,j}
 =\sum_{x\in A}w(x)2^{-b(x)}
 \ge W\,2^{-\sum_xw(x)b(x)/W}
 \gg_\kappa \frac{N}{d\sqrt{\log R\,\log N}},
\]
where we used the convexity of $2^{-t}$ and~\eqref{eq:typed-weight}.

It remains to choose a single coloring for all $i,d,j$. Changing the color of a prime $p>Z$ changes $X_{i,d,j}$ by at most $M/p+1$, the upper bound for its number of multiples in $A$. As in Lemma~\ref{lem:sharp-separation}, the variance bound from the martingale of independent color exposures gives at most $\sum_{Z<p<N}(M/p+1)^2$. Indeed each exposure has conditional range at most $M/p+1$, and the martingale differences are orthogonal. Using $(u+1)^2\le2u^2+2$ and $\sum_{n>Z}n^{-2}\ll Z^{-1}$, we obtain
\[
 \operatorname{Var}(X_{i,d,j})
 \ll M^2/Z+N.
\]
Let $\mathcal L=\log R\,\log N$. Chebyshev's inequality gives a probability of falling below half the expectation of at most
\[
 O_\kappa\left(\frac{\mathcal L}{Z}
             +\frac{R^2\mathcal L}{N}\right)
\]
uniformly in $i,d,j$. There are at most $2hR$ such choices. Their total failure probability tends to zero because $R=(\log N)^{1/4}$ and $Z=(\log N)^4$. A coloring with no failures therefore exists, proving~\eqref{eq:typed-sep-count}.
\end{proof}

\begin{lemma}[Coprime harmonic mass of small types]\label{lem:typed-harmonic-mass}
For $\mathcal D_R$ as above, as $R\to\infty$,
\[
 \sum_{\substack{d,e\in\mathcal D_R\\\gcd(d,e)=1}}\frac1{de}
 \asymp (\log R)^2.
\]
\end{lemma}
\begin{proof}
Let $H=\sum_{1\le m\le R,\ m\text{ odd}}1/m\asymp\log R$. Choose two independent odd integers $d,e$ from $[1,R]$, assigning probability $1/(mH)$ to $m$. For an odd prime $p$, the probability that $p\mid d$ is at most $1/p$, since the harmonic sum over odd multiples of $p$ is at most $H/p$. The probability that $p^2\mid d$ is at most $1/p^2$, and similarly for $e$. Independence gives $\Pr(p\mid d,\ p\mid e)\le p^{-2}$. The union bound shows that the probability that either integer is not squarefree or that the two are not coprime is at most
\[
 3\sum_{p\text{ odd}}p^{-2}
 \le 3\sum_{k\ge1}(2k+1)^{-2}
 \le 3\left(\frac19+\int_1^\infty\frac{dt}{(2t+1)^2}\right)
 =\frac56.
\]
Thus the required sum is at least $H^2/6$ and at most $H^2$.
\end{proof}

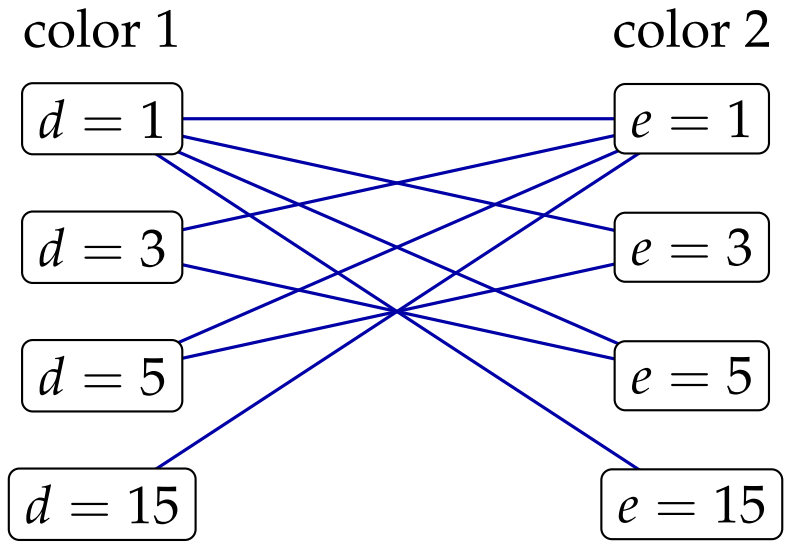
\begin{figure}[!htbp]
\centering
\begin{tikzpicture}[x=1cm,y=1cm,font=\small,dot/.style={circle,fill=black,inner sep=2pt},core/.style={circle,fill=blue!65!black,inner sep=2.7pt},leaf/.style={circle,fill=black!65,inner sep=1.8pt},term/.style={circle,fill=teal!70!black,inner sep=2.8pt},num/.style={circle,draw,fill=white,inner sep=1.5pt,minimum size=5.5mm},numblue/.style={num,draw=blue!70!black,fill=blue!9},numred/.style={num,draw=red!65!black,fill=red!8},boxnode/.style={rectangle,rounded corners=2pt,draw,fill=white,inner sep=3pt},blue/.style={blue!65!black,semithick},light/.style={black!60},red/.style={red!65!black,semithick}]
\coordinate (a0) at (0.000,1.650);
\coordinate (b0) at (3.900,1.650);
\coordinate (a1) at (0.000,0.800);
\coordinate (b1) at (3.900,0.800);
\coordinate (a2) at (0.000,-0.050);
\coordinate (b2) at (3.900,-0.050);
\coordinate (a3) at (0.000,-0.900);
\coordinate (b3) at (3.900,-0.900);
\draw[blue] (a0)--(b0);
\draw[blue] (a0)--(b1);
\draw[blue] (a0)--(b2);
\draw[blue] (a0)--(b3);
\draw[blue] (a1)--(b0);
\draw[blue] (a1)--(b2);
\draw[blue] (a2)--(b0);
\draw[blue] (a2)--(b1);
\draw[blue] (a3)--(b0);
\node[boxnode] at (a0) {$d=1$};
\node[boxnode] at (b0) {$e=1$};
\node[boxnode] at (a1) {$d=3$};
\node[boxnode] at (b1) {$e=3$};
\node[boxnode] at (a2) {$d=5$};
\node[boxnode] at (b2) {$e=5$};
\node[boxnode] at (a3) {$d=15$};
\node[boxnode] at (b3) {$e=15$};
\node at (0.000,2.250) {color 1};
\node at (3.900,2.250) {color 2};
\end{tikzpicture}
\caption[Divisor-pattern type-class graph]{Type-class graph for divisor patterns $1,3,5,15$ on the two sides of the bipartite core. Each rectangle denotes a class of $m_d$ vertices, and each line represents all edges between the corresponding classes. The rule is $\gcd(d,e)=1$. Only these four types are displayed.}
\label{fig:divisor-type-core}
\end{figure}

\begin{theorem}[Improved connected extremal order]\label{thm:typed-extremal}
For every sufficiently large integer $N$, there exists a connected uniformly prime bipartite graph of order $N$ with
\[
 \Omega\left(\frac{N^2\log\log N}{\log N}\right)
\]
edges. \end{theorem}
\begin{proof}
First suppose $N$ is even. Set $R=(\log N)^{1/4}$ and $\mathcal D_R$ as in Lemma~\ref{lem:typed-prime-separation}. Choose a sufficiently small absolute constant $a_0>0$, and for $d\in\mathcal D_R$ put
\[
 m_d=\left\lfloor\frac{a_0N}{d\sqrt{\log R\,\log N}}\right\rfloor.
\]
Define a bipartite graph $K$ with two sets of vertices indexed by the colors $1,2$. In each set, the class indexed by $d$ has $m_d$ vertices. Between the two sets place all edges between classes $d,e$ precisely when $\gcd(d,e)=1$. In particular, the classes of type $1$ have neighbors in every class of the other color. Since all $m_d$ are positive for sufficiently large $N$, the graph is connected.

Uniformly for $d\le R$, the argument of the floor tends to infinity, \linebreak[4]so $m_d\ge a_0N/(2d\sqrt{\log R\,\log N})$. Since Lemma~\ref{lem:typed-harmonic-mass} gives $\sum_{d\in\mathcal D_R}1/d\asymp\log R$, the order $k=2\sum_{d\in\mathcal D_R}m_d$ of $K$ satisfies
\[
 k\asymp\frac{N\log R}{\sqrt{\log R\,\log N}}=o(N).
\]
The same lemma implies
\[
 \begin{aligned}
 |E(K)|&=\sum_{\substack{d,e\in\mathcal D_R\\\gcd(d,e)=1}}m_dm_e\\
 &\gg\frac{N^2}{\log R\,\log N}
       \sum_{\substack{d,e\in\mathcal D_R\\\gcd(d,e)=1}}\frac1{de}
 \gg\frac{N^2\log R}{\log N}.
 \end{aligned}
 \tag{\ref{thm:typed-extremal}a}\label{eq:typed-core-edges}
\]

Use the two-corona assembly of Theorem~\ref{thm:connected-near-quadratic}, with a power of two $L\in[N/4,N/2]$ and distinguished vertex $v$ of type $1$ and color $1$. Since $k=o(N)$, the coronas have positive orders.

Let an arbitrary interval $I$ of $N$ positive consecutive integers be partitioned into $I_1,I_2$ of lengths $L,N-L$. Use Lemma~\ref{lem:typed-prime-separation} with $h=2,\kappa=1/4$. Choose a label of type $1$, color $1$ in $I_1$, avoiding the first two positions of $I_1$, for the vertex $v$. Choose labels from $I_2$ for the remaining vertices of each type and color, avoiding its first two positions. For each type the two sets of eligible labels may overlap, but by~\eqref{eq:typed-sep-count}, taking $a_0$ sufficiently small guarantees at least $2m_d+2$ candidates in each set. Greedy choice therefore supplies the two required disjoint sets of labels of that type. Sets for different types are disjoint by the exact small-prime condition.

Every edge of $K$ now has coprime endpoint labels. Indeed, both are odd. If a common prime is at most $R$, it divides both types, contrary to the edge condition. If it is greater than $R$, it must be smaller than $N$ because it divides the difference of two distinct labels of $I$. The two labels would then require opposite colors for this prime, which is impossible.

The selected labels satisfy the common assembly hypotheses, including the $1\pmod4$ restriction from Lemma~\ref{lem:typed-prime-separation}. Hence its labeling and odd-order extension give a connected bipartite uniformly prime host. Finally $\log R=\frac14\log\log N$ in~\eqref{eq:typed-core-edges}, proving the assertion.
\end{proof}

The graph in Theorem~\ref{thm:typed-extremal} has a dense induced core of order $\Theta(N\sqrt{\log\log N/\log N})$. Its edge count is of larger order than that of any single complete bipartite core in an $N$-vertex uniformly prime graph: Corollary~\ref{cor:sharp-up-biclique} bounds the number of edges in every such core by $O(N^2/\log N)$. The theorem therefore separates the extremal order for an arbitrary bipartite uniformly prime graph from the extremal order for its complete bipartite subgraphs. The multiscale construction of Theorem~\ref{thm:upg-density-transfer} resolves the positive-density question with the sharp coefficient.

\section{Grouped prime patterns and a logarithmic-power saving}\label{nav:sec:grouped-cores}
The exact divisor patterns used above require separate supply estimates for all the types. We can enlarge the range of primes by recording only whether a label is divisible by at least one prime from each of a number of groups. The group partition is fixed in advance, independently of the starting interval. An edge between two group patterns will require those patterns to be disjoint. This weaker description of the small prime divisors allows a substantially larger cutoff while retaining enough edges. The product distribution of group patterns is related to the classical Kubilius model for small prime divisors; see Ford~\cite{FordAnatomy2025} and the recent work of Gorodetsky~\cite{Gorodetsky2026}. For our purposes the estimates must be uniform over arbitrarily translated intervals, and the multiplicative accuracy of each good pattern is needed for a fixed core. We establish the required version directly from the fundamental lemma and use Hall's theorem to handle exceptional patterns.

\begin{definition}[Grouped prime patterns and their product distribution]\label{def:group-pattern}
Given a partition of the odd primes at most $z$ into groups $\mathcal P_1,\ldots,\mathcal P_g$, the grouped pattern of a label $x$ is
\[
 S(x)=\{i\in\{1,\ldots,g\}:p\mid x\text{ for some }p\in\mathcal P_i\}.
\]
If $q_i=1-\prod_{p\in\mathcal P_i}(1-1/p)$, the product-model weight of a pattern $S$ is
\[
 \nu(S)=\prod_{i\in S}q_i\prod_{i\notin S}(1-q_i).
\]
This is a probability distribution on subsets of $\{1,\ldots,g\}$; it is not an assertion that translated finite intervals have exactly these frequencies.
\end{definition}

\begin{lemma}[A partition of the small primes]\label{lem:grouped-primes}
For every sufficiently large real $z$, partition the odd primes at most $z$ into nonempty groups $\mathcal P_1,\ldots,\mathcal P_g$ and put
\[
 w_i=-\sum_{p\in\mathcal P_i}\log(1-1/p),\qquad q_i=1-e^{-w_i}.
\]
For $S\subseteq[g]$, let $\nu(S)=\prod_{i\in S}q_i\prod_{i\notin S}(1-q_i)$. The partition can be chosen so that
\[
 g=\frac{\log\log z}{\log2}+O(1),\qquad
 \nu(S)\asymp\frac1{\log z}\quad(S\subseteq[g]),\qquad
 \sum_{S\subseteq[g]}\nu(S)=1.
 \tag{\ref{lem:grouped-primes}a}\label{eq:grouped-probabilities}
\]
In particular, $2^g\asymp\log z$ and $3^g\asymp(\log z)^{\log3/\log2}$.
\end{lemma}
\begin{proof}
Form successive groups in increasing prime order, closing a group as soon as its weight reaches $\log2$; merge any final nonempty lighter remainder with the last closed group. If $p_i$ is the last prime in the $i$th closed group before the final merge, the cumulative mass through $p_i$ is at least $i\log2$. Mertens' estimate bounds this mass above by $\log\log p_i+C$ with an absolute $C$, so $\log p_i\ge c2^i$. The excess of each closed group above $\log2$ is at most $-\log(1-1/p_i)\ll1/p_i$; these excesses have a bounded sum, and the final merge adds less than $\log2$. Hence
\[
 \log\log z+O(1)=\sum_iw_i=g\log2+O(1).
 \tag{\ref{lem:grouped-primes}b}\label{eq:grouped-total-weight}
\]
Write $w_i=\log2+e_i$ with $e_i\ge0$ and $\sum_i e_i=O(1)$. We have
\[
 \nu(S)=\exp(-\textstyle\sum_iw_i)\prod_{i\in S}(e^{w_i}-1).
\]
Each factor is at least one, and $\log(e^w-1)\le2(w-\log2)$ for $w\ge\log2$, by differentiation. Thus the product is bounded above by an absolute constant, proving the uniform two-sided estimate. The sum of the pattern probabilities is one by expansion of the product of $q_i+(1-q_i)$.
\end{proof}

\begin{lemma}[Simultaneous selection of prime-group patterns]\label{lem:grouped-selection}
Fix $0<\alpha<\eta<1$, $\kappa>0$, and a positive integer $h$. Put
\[
 z=\exp((\log N)^\alpha),\qquad
 v=\lceil(\log\log N)^2\rceil,
\]
and choose the groups and probabilities $\nu(S)$ of Lemma~\ref{lem:grouped-primes}. There exist constants $c>0$ and $C>0$ depending only on these fixed parameters such that the following holds for all sufficiently large $N$. Let $I$ be any interval of $N$ consecutive positive integers, and let $I_1,\ldots,I_h$ be subintervals each of length at least $\kappa N$. There is a collection $\mathcal G\subseteq 2^{[g]}$ of good patterns with
\[
 |2^{[g]}\setminus\mathcal G|
 \ll_{\alpha,\eta,\kappa,h}(\log N)^{\eta-(1-\alpha)/2},
 \tag{\ref{lem:grouped-selection}b}\label{eq:grouped-exceptional}
\]
and a two-coloring of the primes $z<p<N$ such that, for every $i$, $S\in\mathcal G$ and color $j\in\{1,2\}$, at least
\[
 cN\,\nu(S)\sqrt{\frac{\log z}{\log N}}\;v^{-C}
 \tag{\ref{lem:grouped-selection}a}\label{eq:grouped-selection-count}
\]
labels $x\in I_i$ have all three properties:
\begin{enumerate}
\item $x\equiv1\pmod4$;
\item the set of indices $\ell$ for which a prime in $\mathcal P_\ell$ divides $x$ is exactly $S$;
\item every prime $z<p<N$ dividing $x$ has color $j$.
\end{enumerate}
All estimates are uniform in the initial integer of $I$.
\end{lemma}
\begin{proof}
Color the primes $z<p<N$ independently and uniformly. For $z\le U<N$, put
\[
 V_j(U)=\prod_{\substack{z<p\le U\\p\text{ of color different from }j}}(1-1/p).
\]
By independence and Mertens' theorem,
\[
 \mathbb E V_j(U)=\prod_{z<p\le U}(1-1/(2p))
 \asymp\sqrt{\frac{\log z}{\log U}}.
 \tag{\ref{lem:grouped-selection}c}\label{eq:grouped-sieve-product}
\]
Indeed, the logarithm of $1-1/(2p)$ differs from one half of the logarithm of $1-1/p$ by $O(p^{-2})$, whose sum is bounded.

We first establish a uniform estimate for exact group patterns, including the relative error. Let $A'$ consist of $m$ consecutive terms of a progression of common difference four, where
\[
 \exp((\log N)^\eta)\le m\le N,
 \qquad U=m^{1/v}.
\]
For large $N$, $U\ge z$ uniformly in $m$, by $\eta>\alpha$. Conditional on any coloring of the primes up to $U$, the number of labels in $A'$ whose exact group pattern is $S$ and which avoid the primes of the other color in $(z,U]$ is
\[
 (1+o(1))m\,\nu(S)V_j(U),
 \tag{\ref{lem:grouped-selection}d}\label{eq:grouped-exact-sieve}
\]
uniformly over all the indicated choices, including the starting integer.

To see this, the condition on each group outside $S$ is avoidance of all its primes, whereas each group in $S$ must contain a divisor. Apply inclusion--exclusion over the latter groups. Each term counts the integers avoiding a specified set of odd primes at most $U=m^{1/v}$. Apply Lemma~\ref{lem:level-dependent-sieve} with level $\lfloor m^{3/4}\rfloor$ and cutoff $U=m^{1/v}$. Its parameter is at least $v/2$ throughout the stated range of $m$. The absolute error per term is bounded by
\[
 O\left(me^{-v/2}+m^{3/4}\right).
\]
All sieving primes are coprime to four, so the level-dependent sieve applies directly to the progression. The groups remain the original groups at scale $N$, including when the length of the progression is $m$; rounding a real sieve cutoff down does not alter any prime set. The inclusion--exclusion of the main terms is exactly $m\,\nu(S)V_j(U)$, since the groups are disjoint. By~\eqref{eq:grouped-probabilities}, there are at most $2^g=(\log N)^{O(1)}$ error terms. Also, for every coloring,
\[
 \nu(S)V_j(U)\gg\frac{1}{\log z\,\log N},
\]
because $V_j(U)$ is at least the product over all primes up to $U$. The total relative error is bounded by $O(2^g\log z\log N(e^{-v/2}+m^{-1/4}))$, which tends to zero: $e^{-v/2}$ is smaller than every fixed negative power of $\log N$, and $m^{-1/4}$ is likewise uniformly smaller than every such power in the stated range of $m$. This proves~\eqref{eq:grouped-exact-sieve}. In particular, taking expectations using~\eqref{eq:grouped-sieve-product} yields estimates with absolute upper and lower comparison constants (for the fixed parameters), of order
\[
 m\,\nu(S)\sqrt{\frac{v\log z}{\log m}}.
 \tag{\ref{lem:grouped-selection}e}\label{eq:grouped-short-weight}
\]

Now fix $i,S,j$. Let $A$ be the labels in $I_i$ congruent to one modulo four, so $M=|A|\asymp_\kappa N$, and set $Y=M^{1/v}$. For $x\in A$, let $w(x)$ be zero unless its group pattern is $S$, and otherwise let $w(x)$ be the probability that it avoids primes of the other color in $(z,Y]$. From~\eqref{eq:grouped-short-weight},
\[
 W:=\sum_{x\in A}w(x)
 \asymp_\kappa M\,\nu(S)\sqrt{\frac{v\log z}{\log N}}.
 \tag{\ref{lem:grouped-selection}f}\label{eq:grouped-weight}
\]
For a prime $Y<p<N$, write $W_p=\sum_{x\in A,\ p\mid x}w(x)$. The quotients of the multiples of $p$ in $A$ form a progression of common difference four, with $m_p=M/p+O(1)$ terms. Division by $p>Y$ preserves divisibility by all primes at most $Y$. Put
\[
 T_0=\frac{M}{2\exp((\log N)^\eta)}.
\]
For $Y<p\le T_0$, we have $m_p\ge\exp((\log N)^\eta)$, $m_p\asymp M/p$ and $m_p^{1/v}\le Y$. Dropping the color conditions for primes above $m_p^{1/v}$ and applying the upper bound in~\eqref{eq:grouped-short-weight} gives
\[
 W_p\ll \nu(S)\frac{M}{p}
           \sqrt{\frac{v\log z}{\log(2M/p)}}.
 \tag{\ref{lem:grouped-selection}g}\label{eq:grouped-multiples}
\]
The prime sum needed here satisfies
\[
 \sum_{M^{1/v}<p<M}\frac{1}{p\sqrt{\log(2M/p)}}
 \ll \frac{1+\log v}{\sqrt{\log M}}.
 \tag{\ref{lem:grouped-selection}h}\label{eq:grouped-prime-sum}
\]
For $M^{1/v}<p\le\sqrt M$, the logarithmic denominator is comparable to $\sqrt{\log M}$ and partial summation with $\pi(t)\ll t/\log t$ bounds the sum of reciprocals by $O(1+\log v)$. For $\sqrt M<p<M$, the same argument as in~\eqref{eq:typed-prime-sum}, restricted to this range, gives $O(1/\sqrt{\log M})$ with an absolute constant. Hence~\eqref{eq:grouped-multiples}--\eqref{eq:grouped-prime-sum} bound the contribution from $Y<p\le T_0$ by $O_\kappa(W(1+\log v))$.

For $T_0<p<N$ the trivial bound $W_p\le M/p+1$ suffices. Since $\log T_0=\log N-(\log N)^\eta+O_\kappa(1)$, partial summation and the prime-counting upper bound give
\[
 \sum_{T_0<p<N}W_p
 \ll_\kappa M(\log N)^{\eta-1}+\frac{N}{\log N}.
 \tag{\ref{lem:grouped-selection}i}\label{eq:grouped-tail}
\]
By the uniform lower bound for $\nu(S)$ in~\eqref{eq:grouped-probabilities}, equation~\eqref{eq:grouped-weight} gives
\[
 W\gg_\kappa\frac{N\sqrt v}{\sqrt{\log z\,\log N}}
       =N\sqrt v\,(\log N)^{-(1+\alpha)/2}.
\]
The bound~\eqref{eq:grouped-tail} is not necessarily small compared with $W$ for each pattern. Instead, for each fixed $i,j$ we sum the large-prime contribution over all patterns $S$. For each $x\in A$, the weights $w(x)$ for different $S$ sum to at most one, since $x$ has just one exact pattern. Consequently,
\[
 \sum_{S\subseteq[g]}\ \sum_{T_0<p<N} W_p
 \le \sum_{T_0<p<N}(M/p+1)
 \ll_\kappa N(\log N)^{\eta-1}.
\]
Here $W_p$ on the left is understood for the indicated pattern $S$. For fixed $i,j$, mark a pattern exceptional if $\sum_{T_0<p<N}W_p>W$. The uniform lower bound for $W$ just obtained implies that the number of such patterns is at most
\[
 O_\kappa\left((\log N)^{\eta-(1-\alpha)/2}/\sqrt v\right).
\]
Discard patterns exceptional for any of the $2h$ choices of $i,j$. Their union has the bound~\eqref{eq:grouped-exceptional}; the complement is $\mathcal G$. For each $S\in\mathcal G$ the contribution from $p>T_0$ is at most $W$. Combining the two ranges gives
\[
 \sum_{Y<p<N}W_p\ll_\kappa W(1+\log v).
 \tag{\ref{lem:grouped-selection}j}\label{eq:grouped-weighted-tail}
\]

Let $b(x)$ be the number of distinct primes in $(Y,N)$ dividing $x$. If $X_{i,S,j}$ denotes the number of labels satisfying all three conditions, independence of the colors above $Y$ and Jensen's inequality give
\[
 \begin{aligned}
 \mathbb E X_{i,S,j}
 &=\sum_{x\in A}w(x)2^{-b(x)}\\
 &\ge W\,2^{-\sum_xw(x)b(x)/W}
 \gg N\,\nu(S)\sqrt{\frac{\log z}{\log N}}\;v^{-C},
 \end{aligned}
 \tag{\ref{lem:grouped-selection}k}\label{eq:grouped-expectation}
\]
for a sufficiently large fixed $C$, using~\eqref{eq:grouped-weight} and~\eqref{eq:grouped-weighted-tail}.

Finally, changing the color of a single prime $p>z$ changes $X_{i,S,j}$ by at most $M/p+1$. The independent-exposure martingale bound therefore gives variance at most $\sum_{z<p<N}(M/p+1)^2\le 2M^2\sum_{n>z}n^{-2}+2N\ll M^2/z+N$, since there are at most $N$ exposed primes. As $M\le N$,
\[
 \operatorname{Var}(X_{i,S,j})\ll N^2/z+N.
\]
The probability of falling below half the expectation is at most
\[
 O\left((\log z)(\log N)v^{2C}(z^{-1}+N^{-1})\right)
\]
by~\eqref{eq:grouped-probabilities} and~\eqref{eq:grouped-expectation}. The number of choices with $S\in\mathcal G$ is at most $2h\,2^g=(\log N)^{O(1)}$; their total failure probability tends to zero since $z=\exp((\log N)^\alpha)$. There is thus a single coloring satisfying~\eqref{eq:grouped-selection-count} simultaneously for every good pattern and required interval.
\end{proof}

\begin{lemma}[Injective downward-compatible representatives]\label{lem:grouped-hall}
Let $1\le k\le g$. Suppose $\mathcal G\subseteq2^{[g]}$ omits at most $B<2^k$ subsets. For every collection $\mathcal T$ of sets of size at least $k$, there is an injection $F:\mathcal T\to\mathcal G$ such that $F(S)\subseteq S$ for all $S\in\mathcal T$. The bound $B<2^k$ is sharp for arbitrary omitted families.
\end{lemma}
\begin{proof}
For a nonempty subcollection $\mathcal U\subseteq\mathcal T$, choose a $k$-set $R$ contained in a member of $\mathcal U$. Its downward closure $\mathcal D=\bigcup_{S\in\mathcal U}2^S$ contains $\mathcal U$ as well as all $2^k-1$ proper subsets of $R$, which have size less than $k$ and hence lie outside $\mathcal U$. Thus $|\mathcal G\cap\mathcal D|\ge |\mathcal U|+2^k-1-B\ge|\mathcal U|$. Hall's theorem gives the injection by joining each requested type to its good subsets. Conversely, omitting every subset of a fixed $k$-set $R$ leaves no representative for $\mathcal T=\{R\}$, even without an injectivity condition.
\end{proof}

\begin{figure}[!htbp]
\centering
\begin{tikzpicture}[font=\small,boxnode/.style={rectangle,draw,rounded corners=2pt,inner sep=4pt}]
\coordinate (a0) at (0,0);
\coordinate (a1) at (0,-1);
\coordinate (a2) at (0,-2);
\coordinate (b0) at (4,0);
\coordinate (b1) at (4,-1);
\coordinate (b2) at (4,-2);
\draw[blue!65!black,thick] (a0)--(b1);
\draw[blue!65!black,thick] (a0)--(b2);
\draw[blue!65!black,thick] (a1)--(b0);
\draw[blue!65!black,thick] (a1)--(b2);
\draw[blue!65!black,thick] (a2)--(b0);
\draw[blue!65!black,thick] (a2)--(b1);
\node[boxnode] at (a0) {$\{1\}$};\node[boxnode] at (a1) {$\{2\}$};\node[boxnode] at (a2) {$\{3\}$};
\node[boxnode] at (b0) {$\{1\}$};\node[boxnode] at (b1) {$\{2\}$};\node[boxnode] at (b2) {$\{3\}$};
\node at (0,.65) {side 1};\node at (4,.65) {side 2};
\end{tikzpicture}
\caption[Fixed-rank grouped-pattern type graph]{The fixed-rank class graph for $g=3$ and $l=1$. Each class contains $m$ vertices. Cross-class edges occur exactly between disjoint types.}
\label{fig:group-pattern-core}
\end{figure}
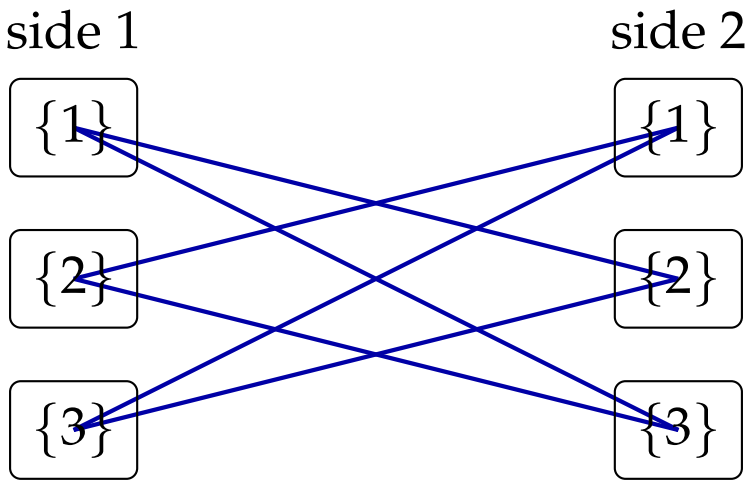

\begin{figure}[!htbp]
\centering
\begin{tikzpicture}[font=\small,boxnode/.style={rectangle,draw,rounded corners=2pt,inner sep=4pt}]
\coordinate (l0) at (0,0);
\coordinate (l1) at (0,-1);
\coordinate (l2) at (0,-2);
\coordinate (r0) at (4,0);
\coordinate (r1) at (4,-1);
\coordinate (r2) at (4,-2);
\draw[blue!65!black,thick] (l0)--(r0);
\draw[blue!65!black,thick] (l1)--(r2);
\draw[blue!65!black,thick] (l2)--(r1);
\draw[gray!60] (l0)--(r1);
\draw[gray!60] (l1)--(r0);
\draw[gray!60] (l2)--(r2);
\node[boxnode] at (l0) {$\{1,2\}$};\node[boxnode] at (l1) {$\{1,3\}$};\node[boxnode] at (l2) {$\{2,3\}$};
\node[boxnode] at (r0) {$\{1\}$};\node[boxnode] at (r1) {$\{2\}$};\node[boxnode] at (r2) {$\{3\}$};
\node at (0,.65) {prescribed types};\node at (4,.65) {good types};
\end{tikzpicture}
\caption[Injective downward-compatible matching]{Distinct good subsets (blue matching) for prescribed types; edges represent downward containment. Only some good types are displayed.}
\label{fig:downward-pattern-matching}
\end{figure}
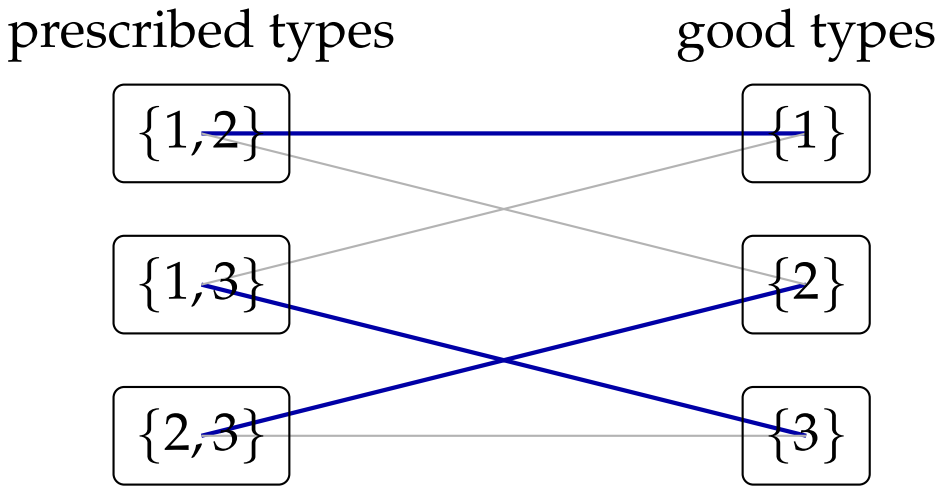

\begin{theorem}[A logarithmic-power improvement]\label{thm:grouped-extremal}
Let $t_*$ be the unique solution in $(1/3,1/2)$ of $(1-2t_*)^2=2t_*^3$, and set
\[
 \varepsilon_*=\frac{\log(t_* /(1-2t_*))}{\log2}=0.25276428\ldots.
\]
For every fixed $0<\varepsilon<\varepsilon_*$ and every sufficiently large integer $N$, there is a connected uniformly prime bipartite graph of order $N$ with $\Omega_\varepsilon(N^2/(\log N)^{1-\varepsilon})$ edges. In particular the construction works with $\varepsilon=63/250$.
\end{theorem}
\begin{proof}
For $0<t<1/2$ put
\[
 H(t)=-2t\log t-(1-2t)\log(1-2t),\qquad
 f(t)=\frac{H(t)-\log2}{(3-2t)\log2}.
\]
Differentiation gives $\operatorname{sgn}f'(t)=\operatorname{sgn}(2\log(1-2t)-3\log t-\log2)$. The latter function is strictly decreasing, positive at $1/3$, and tends to negative infinity as $t\to1/2$. Hence $f$ is maximized at $t_*$, and the derivative equation gives $f(t_*)=\varepsilon_*$. Choose fixed $1/3<t<1/2$ and $0<\alpha<1/(3-2t)$ with $\alpha(H(t)/\log2-1)>\varepsilon$, possible by the strict hypothesis on $\varepsilon$. Choose $\eta$ such that
\[
 \alpha<\eta<\frac{1-\alpha}{2}+\alpha t.
 \tag{\ref{thm:grouped-extremal}a}\label{eq:grouped-parameter}
\]
The interval is nonempty and its upper endpoint is less than one. Use $z,v,g$ of Lemma~\ref{lem:grouped-selection} with $h=2$ and $\kappa=1/4$. For a sufficiently small positive constant $a_0$ put
\[
 l=\lfloor tg\rfloor,\qquad \mathcal T=\{S\subseteq[g]:|S|=l\},\qquad
 m=\left\lfloor\frac{a_0N}{\sqrt{\log z\log N}}v^{-C}\right\rfloor,
\]
where $C$ is from that lemma. For large $N$, $l\ge1$, $m\ge1$ and $g\ge2l+1$.

Define a fixed bipartite graph $K$ with $m$ vertices of every type $S\in\mathcal T$ on each side, and all edges between opposite classes of disjoint types. The graph of types is the bipartite Kneser graph after complementation on one side. Any two $l$-sets differing in one element have a common disjoint $l$-set because $g\ge2l+1$. Sequences of single-element exchanges connect the types on each side, and each has an opposite neighbor. Thus the graph and its positive blow-up are connected. Its order $k=2m\binom gl\le2m2^g=o(N)$ since $\alpha<1$. The number of ordered disjoint pairs of types is $\binom gl\binom{g-l}{l}=g!/(l!^2(g-2l)!)$; Stirling's formula gives its logarithm as $gH(t)+O(\log g)$. Hence
\begin{align}
 |E(K)|&=m^2\binom gl\binom{g-l}{l}\notag\\
 &=N^2(\log N)^{-1-\alpha+\alpha H(t)/\log2+o(1)}
 \gg_\varepsilon N^2/(\log N)^{1-\varepsilon}.
 \tag{\ref{thm:grouped-extremal}b}\label{eq:grouped-edges}
\end{align}
Here $g=(\alpha/\log2)\log\log N+O(1)$, and $v^{-2C}$ and the Stirling error are absorbed in the $o(1)$ exponent. The integer part in $m$ is harmless since its argument tends to infinity.

For even $N$ use the two-corona assembly of Theorem~\ref{thm:connected-near-quadratic}, with $L\in[N/4,N/2]$ a power of two and an arbitrary distinguished vertex of $K$. Its size condition follows from $k=o(N)$.

Partition any translated interval into blocks of lengths $L,N-L$. Apply Lemma~\ref{lem:grouped-selection}. The omitted-pattern count satisfies $B=O((\log N)^{\eta-(1-\alpha)/2})=o(2^l)$ by~\eqref{eq:grouped-parameter}, since $2^l=(\log N)^{\alpha t+o(1)}$. Lemma~\ref{lem:grouped-hall} supplies an injective map $F:\mathcal T\to\mathcal G$ with $F(S)\subseteq S$. Assign each class on each side labels of actual pattern $F(S)$ and the corresponding large-prime color. At least $cN v^{-C}/\sqrt{\log z\log N}$ eligible labels exist per pattern and color in each block. Each actual pattern is used by at most one class on either side, so $2m+2$ labels per pool suffice even if the two color pools overlap and the first two positions in each block are excluded. Choose the distinguished label in the first block, all others in the second. Every edge has coprime endpoint labels: both are odd; a common prime up to $z$ would lie in both disjoint requested types, and a common prime greater than $z$, necessarily below $N$, would have to receive both colors.

The labels furnished by Lemma~\ref{lem:grouped-selection} are $1\pmod4$, so the common assembly applies. Its odd-order extension also preserves connectedness, bipartiteness and the core edge count in~\eqref{eq:grouped-edges}.

For an explicit choice take $t=7/20$, $\alpha=217/500$, $\eta=869/2000$. They satisfy~\eqref{eq:grouped-parameter}, and $\alpha(H(t)/\log2-1)>63/250$, equivalently $20^{2170}>2^{3430}7^{1519}6^{651}$, an exact integer inequality. Taking $\varepsilon=63/250$ gives the displayed bound.
\end{proof}

The exact group-pattern counts also appear in the pattern-averaged allocation of Section~\ref{nav:sec:pattern-averaging}; there they are used to choose a few disjoint good patterns for unequal multipartite cores. The grouped-prime construction combines a high-accuracy sieve with a injective downward matching that tolerates exceptional group patterns. It improves the divisor-pattern bound of Theorem~\ref{thm:typed-extremal} by a positive power of $\log N$, and cannot be obtained from a single complete bipartite core, by Corollary~\ref{cor:sharp-up-biclique}. The grouped pattern cutoff here is subpolynomial in $N$. The subsequent multiscale padded-pair construction reaches every prime below $N$ and resolves the exact density problem.

\section{Interval extremal bounds by fractional clique couplings}\label{nav:sec:interval-turan}

The interval coprimality graph itself has an extremal theory: even though a uniformly prime graph must embed in every such graph of its order, a subgraph of a single interval graph need not be uniformly prime. We keep these two extremal questions distinct.

\begin{lemma}[Primewise clique coupling]\label{lem:primewise-clique-coupling}
Let $k\ge2$, let $\mathcal P$ be a finite set of primes all at least $k-1$, and put
\[
 \mu_{\rm pat}(S)=\prod_{p\in S}p^{-1}\prod_{p\in\mathcal P\setminus S}(1-p^{-1}),
 \qquad J=\prod_{p\in\mathcal P}(1-p^{-2})
 \quad(S\subseteq\mathcal P).
\]
There exist random pairwise disjoint subsets $S_1,\ldots,S_k$ of $\mathcal P$ such that every two distinct slots $i,j$ have joint distribution
\[
 \Pr(S_i=S,S_j=T)=J^{-1}\mu_{\rm pat}(S)\mu_{\rm pat}(T)\mathbf1_{S\cap T=\varnothing}.
\]
\end{lemma}
\begin{proof}
Independently for each prime $p$, place $p$ in one specified slot with probability $1/(p+1)$ for each of the $k$ slots, and in no slot with probability $(p+1-k)/(p+1)$. These are nonnegative probabilities summing to one. For two specified slots the coordinate probabilities for $(1,0),(0,1),(0,0),(1,1)$ are $1/(p+1),1/(p+1),(p-1)/(p+1),0$. These are exactly the probabilities for two independent Bernoulli variables of parameter $1/p$, conditioned not to be simultaneously one. Multiplication over primes proves the formula.
\end{proof}

For an interval $I=[a,a+N-1]$ of positive integers, use the notation $H_I$ of Definition~\ref{def:interval-graph} and write $H_I(y)$ for its truncated coprimality graph, in which distinct labels are joined whenever they have no common prime divisor at most $y$. Write $\operatorname{cut}(H)$ for the maximum cut size and $\operatorname{ex}(H,K_s)$ for the maximum number of edges of a spanning $K_s$-free subgraph of $H$.

\begin{theorem}[Sharp triangle-free extremum in coprimality intervals]\label{thm:interval-triangle-free-extremum}
Uniformly in the starting integer $a$, as $N\to\infty$,
\[
 \operatorname{cut}(H_I)=\frac{2N^2}{\pi^2}
 +O\!\left(\frac{N^2}{\log N\log\log N}\right),
 \qquad
 \operatorname{ex}(H_I,K_3)=\frac{2N^2}{\pi^2}
 +O\!\left(\frac{N^2}{\log N\log\log N}\right).
\]
The parity cut attains the leading term. Moreover
$e(H_I)=3N^2/\pi^2+O(N^2/(\log N\log\log N))$ uniformly in $a$.
\end{theorem}
\begin{proof}
Let $y=\tfrac12\log N$, $P=\prod_{p\le y}p$, $J_y=\prod_{p\le y}(1-p^{-2})$. By the prime number theorem, $P=N^{1/2+o(1)}$. For the prime set $\mathcal P=\{p:p\le y\}$, each type $S$ of divisibility by those primes occupies exactly $P\mu_{\rm pat}(S)$ residue classes modulo $P$. Writing $n_S$ for its multiplicity in $I$, counting complete periods and the remaining partial period gives
\[
 n_S=N\mu_{\rm pat}(S)(1+O(P/N))
\]
with an absolute constant, simultaneously for every type and every $a$. In particular all types occur for large $N$.

Use Lemma~\ref{lem:primewise-clique-coupling} with three slots and, conditional on the three types, choose an interval vertex uniformly and independently within each type. For every ordered pair of distinct compatible vertices $u,v$, the probability of that pair in any two specified slots is
\[
 \frac{\mu_{\rm pat}(S_u)\mu_{\rm pat}(S_v)}{J_y n_{S_u}n_{S_v}}
 =\frac{1+O(P/N)}{J_yN^2}.
\]
If a spanning triangle-free subgraph of $H_I(y)$ has $m$ edges, the number of its edges among the three pairs of selected positions is at most two. This remains true if some selected vertices coincide, since the graph is loopless. Taking expectations gives
\[
 3\frac{2m}{J_yN^2}(1+O(P/N))\le2,
 \qquad m\le \frac{J_y N^2}{3}(1+O(P/N)).
\]
This also bounds every triangle-free subgraph of $H_I$.

The parity cut of $H_I(y)$ has $\tfrac14 N^2\prod_{3\le p\le y}(1-p^{-2})(1+O(P/N))=\tfrac13 J_yN^2(1+O(P/N))$ edges: for two independent residue types the ordered compatible opposite-parity probability is $\tfrac12\prod_{3\le p\le y}(1-p^{-2})$, and the type counts above transfer it to $I$. The corresponding count of all edges of $H_I(y)$ is $\tfrac12J_yN^2(1+O(P/N))+O(N)$, with the $O(N)$ correction excluding loops. Any pair removed on passing to $H_I$ shares a prime $y<p<N$, since a common divisor divides the nonzero difference. Each such prime divides at most $\lceil N/p\rceil$ labels, so the number of removed edges is at most
\[
 \sum_{y<p<N}\binom{\lceil N/p\rceil}{2}
 \ll N^2\sum_{p>y}p^{-2}+N\sum_{p<N}p^{-1}
 \ll \frac{N^2}{y\log y}+N\log\log N.
\]
The last estimates follow from the prime number theorem by partial summation and Mertens' theorem, respectively. Also $J_y=6/\pi^2+O(1/(y\log y))$ by the Euler product for $\zeta(2)$. Combining these estimates and using
$\operatorname{cut}(H_I)\le\operatorname{ex}(H_I,K_3)$ proves all assertions.
\end{proof}

\begin{corollary}[Upper bound for triangle-free uniformly prime graphs]\label{cor:upg-triangle-free-upper}
Every triangle-free uniformly prime graph of order $N$ has
\[
 e(G)\le \frac{2}{\pi^2}N^2+O\!\left(\frac{N^2}{\log N\log\log N}\right).
\]
This applies in particular to connected bipartite uniformly prime graphs.
\end{corollary}
\begin{proof}
Any prime labeling on a consecutive interval realizes the graph as a spanning subgraph of the corresponding coprimality graph; apply Theorem~\ref{thm:interval-triangle-free-extremum}.
\end{proof}
The coefficient $2/\pi^2=0.202642\ldots$ is strictly below Mantel's coefficient $1/4$. It is sharp for interval coprimality hosts, but the parity-cut subgraph can vary with the interval. The uniformly prime sharpness follows separately from Theorem~\ref{thm:upg-density-transfer}.

\begin{theorem}[Clique-free upper bounds from restricted primes]\label{thm:interval-clique-free-upper}
Fix integers $r\ge2$ and $k\ge r+1$. Let $t_r(k)$ be the number of edges in the balanced complete $r$-partite graph of order $k$, and put
\[
 v_k=\prod_{p<k-1}(1-p^{-1}),\qquad
 J_k=\prod_{p\ge k-1}(1-p^{-2}).
\]
Then for every interval coprimality graph $H_I$ of order $N$,
\[
 \operatorname{ex}(H_I,K_{r+1})\le
 \left[\frac{3}{\pi^2}-\frac{v_k^2J_k}{2}
 \left(1-\frac{t_r(k)}{\binom{k}{2}}\right)\right]N^2
 +O_k\!\left(\frac{N^2}{\log N\log\log N}\right).
\]
The same bound holds for $K_{r+1}$-free uniformly prime graphs.
\end{theorem}
\begin{proof}
Use the cutoff $y$ and period $P$ of the preceding proof, for $N$ large enough that $y\ge k-1$. Restrict to the set $R$ of interval vertices divisible by no prime less than $k-1$. Its types on $\mathcal P=\{p:k-1\le p\le y\}$ occur with multiplicities $v_kN\mu_{\rm pat}(S)(1+O(P/N))$ by the same complete-period count. Put $J_{k,y}=\prod_{k-1\le p\le y}(1-p^{-2})$. Lemma~\ref{lem:primewise-clique-coupling}, followed by independent uniform selection in the types within $R$, assigns every compatible ordered distinct pair in $R$ probability $(1+O(P/N))/(v_k^2 J_{k,y}N^2)$ in any specified two slots.

For a $K_{r+1}$-free subgraph $G$ of $H_I$, the graph on the $k$ selected slots is $K_{r+1}$-free even if vertices coincide (a clique uses distinct vertices). Tur\'an's theorem therefore bounds its edge count by $t_r(k)$. Taking expectations bounds the edge count within $R$ by
\[
 e(G[R])\le\frac{t_r(k)}{\binom{k}{2}}\,
 \frac{v_k^2 J_{k,y}N^2}{2}(1+O(P/N)).
\]
On the other hand the type count, excluding loops, counts $\tfrac12v_k^2J_{k,y}N^2(1+O(P/N))+O(N)$ edges within $R$ in the truncated host. The large-prime deletion estimate of the preceding proof and $J_{k,y}=J_k+O_k(1/(y\log y))$ give
$e(H_I[R])=v_k^2J_kN^2/2+O_k(N^2/(\log N\log\log N))$.
Subtract the number of missing edges within $R$ from the total host edge bound of Theorem~\ref{thm:interval-triangle-free-extremum}. The uniformly prime assertion follows by embedding in an interval.
\end{proof}
For $r=2,k=3$ this recovers the sharp triangle-free coefficient. For $r=3,k=4$, we have $v_4=1/2$, $J_4=8/\pi^2$ and $t_3(4)=5$, hence the coefficient becomes $17/(6\pi^2)$. For every fixed $r$ the theorem gives a strict improvement over the unrestricted interval edge-density coefficient $3/\pi^2$.

\begin{corollary}[Uniform triangle supersaturation]\label{cor:interval-triangle-supersaturation}
For each fixed $\epsilon>0$ there are constants $c_\epsilon>0$ and $N_\epsilon$ such that every subgraph of an interval coprimality graph of order $N\ge N_\epsilon$ with at least $(2/\pi^2+\epsilon)N^2$ edges contains at least $c_\epsilon N^3$ triangles.
\end{corollary}
\begin{proof}
Choose a fixed $y\ge2$ so large that $J_y/3<2/\pi^2+\epsilon/2$. The three-slot construction in the proof of Theorem~\ref{thm:interval-triangle-free-extremum}, now with this fixed prime set, has expected edge count at least $2+\delta_\epsilon$ for some $\delta_\epsilon>0$ and all sufficiently large $N$, uniformly in the starting integer. Since at most three edges can occur, the probability of obtaining three edges is at least $\delta_\epsilon$. Each ordered distinct triple of interval vertices has probability at most $C_y/N^3$: the numerator of its conditional-type probability is at most one, and each of its fixed type multiplicities is bounded below by a positive constant times $N$. Three edges require distinct vertices, so summing over at most six orders of each triangle gives the result with $c_\epsilon=\delta_\epsilon/(6C_y)$.
\end{proof}

\begin{lemma}[Sharp likelihood scale for the three-slot law]\label{lem:triangle-likelihood-tail}
Let $\mathbb P_z$ be the product law of three independent prime-divisibility patterns on the primes $p\le z$, with Bernoulli probabilities $1/p$, and let $\mathbb Q_z$ be the three-slot law of Lemma~\ref{lem:primewise-clique-coupling}. Put $J=\prod_p(1-p^{-2})=6/\pi^2$. Write $R_z=d\mathbb Q_z/d\mathbb P_z$. For $0<h\to0$, put $L_h=\log\log(1/h)$. Uniformly for $z\ge2$ (including $z=\infty$),
\[
 \mathbb Q_z\!\left(R_z>\left(\frac{e^\gamma}{J}+o(1)\right)L_h\right)=O(h^2).
\]
Here the threshold is a deterministic function of $h$ independent of $z$, and the infinite product law is absolutely continuous with respect to the infinite independent-pattern law.
\end{lemma}
\begin{proof}
A triple with any prime in two or three slots has likelihood zero. On a compatible triple a prime occupied in one slot contributes
\[
 A_p=\frac{p^3}{(p+1)(p-1)^2}
 =\frac{1}{(1-1/p)(1-1/p^2)};
\]
a prime absent from all slots contributes
\[
 B_p=\frac{p^3(p-2)}{(p+1)(p-1)^3}\le1.
\]
For $p=2$ the latter contribution is zero, as required. Under $\mathbb Q_z$ the occupation indicators $X_p$ are independent with means $3/(p+1)$. In the infinite case the finite-prefix densities converge almost surely under the independent law: incompatible triples eventually have zero density, and otherwise $\log A_p=O(1/p)$ while $1-B_p=O(1/p^3)$ for odd $p$. The finite densities are dominated by $\prod_p A_p^{Y_p}$ where $Y_p$ is the independent-law indicator that at least one of the three slots is occupied. This random product has finite expectation, because $\mathbb P(Y_p=1)\le3/p$ and $A_p-1=O(1/p)$. Dominated convergence shows that the infinite product is a density of mass one, with the prescribed finite-prefix marginals, and hence is $R_\infty$.

Let $s=\log(1/h)$ and $y=s\log s$, taking $h$ sufficiently small. Define $T_y=\sum_{y<p\le z}X_p/p$. Since $e^{y/p}-1\le(e-1)y/p$ for $p>y$,
\[
 \mathbb E_{\mathbb Q_z} e^{yT_y}
 \le \exp\left(3(e-1)y\sum_{p>y}p^{-2}\right)\le C
\]
with an absolute constant $C$, even with no upper cutoff. Consequently $\mathbb Q_z(T_y>2/\log s)\le C e^{-2s}=Ch^2$. Off this exceptional event,
\[
 R_z\le \prod_{p\le y}A_p\exp(O(T_y))
 \le (1+o(1))\frac{e^\gamma}{J}\log y
 =\left(\frac{e^\gamma}{J}+o(1)\right)L_h ,
\]
using Mertens' product theorem and $\log y\sim\log s$. All estimates are uniform in $z$.
\end{proof}

\subsection{Stability and nonuniqueness of the triangle-free extremum}

Write $E_I,O_I$ for the even and odd elements of $I$. For $A\subseteq O_I$, let $C_I(A)$ be the spanning subgraph of $H_I$ consisting of all its edges crossing the partition
\[
 (E_I\cup A,\ O_I\setminus A).
\]
Thus $C_I(\varnothing)$ is the parity cut. Write $d_\triangle(G,F)=|E(G)\mathbin{\triangle}E(F)|$ for the edge-edit distance of graphs with the same vertex set.

\begin{lemma}[Uniform lower mass of one-even triangles]\label{lem:one-even-triangle-mass}
In the three-slot sampling of the proof of Theorem~\ref{thm:interval-triangle-free-extremum}, for any $y\ge3$ with $P=\prod_{p\le y}p\le N/2$, each ordered triple of distinct pairwise compatible vertices of $H_I(y)$ with exactly one even vertex has probability at least $c/N^3$, for an absolute $c>0$ independent of $y,I$.
\end{lemma}
\begin{proof}
Compare the three-slot joint type law to the product of three independent type laws $\mu_{\rm pat}$. At $p=2$ the prescribed assignment of the prime to one slot has ratio $(1/3)/(1/8)=8/3$. At each odd prime $p$, if one type contains $p$, the ratio is $p^3/((p+1)(p-1)^2)>1$. If none contains $p$, it is
\[
 \frac{p^3(p-2)}{(p+1)(p-1)^3}
 =1-\frac{2p-1}{(p+1)(p-1)^3}.
\]
The product of these latter factors over all odd primes converges to a positive number, since each factor is positive and the deficits are $O(p^{-3})$. The joint probability of the given types is therefore at least an absolute positive constant times the product of their three $\mu_{\rm pat}$-masses. Divide by their three multiplicities, using $n_S\le(N+P)\mu_{\rm pat}(S)$ from complete-period counting. This proves the assertion, including the case in which two types coincide but the selected vertices are distinct.
\end{proof}

\begin{theorem}[Quantitative stability of the interval triangle-free extremum]\label{thm:interval-triangle-stability}
Let $G\subseteq H_I$ be spanning and triangle-free, let
$\eta=\max\{0,2/\pi^2-e(G)/N^2\}$ and, for $y\ge3$ with $P=\prod_{p\le y}p\le N/2$, put
\[
 \Delta=\eta+\frac{1}{y\log y}+\frac{P}{N}.
\]
For all sufficiently large $N$ there exists $A\subseteq O_I$ such that, with absolute constants,
\[
 d_\triangle(G,C_I(A))\ll \Delta(\log y)^3N^2,
 \qquad e(H_I[A])\ll\Delta\log y\,N^2.
\]
Consequently, along any sequence of intervals of orders $N\to\infty$, a triangle-free subgraph has $e(G)=(2/\pi^2+o(1))N^2$ if and only if it is at edge-edit distance $o(N^2)$ from a cut $C_I(A)$ for which $e(H_I[A])=o(N^2)$.
\end{theorem}
\begin{proof}
Work first in $H_I(y)$; every edge of $G$ lies in this graph. Call a compatible triple with one even and two distinct odd vertices bad if at most one of its three possible edges is in $G$. Let $B$ count such triples, each counted once. In the sampling of Theorem~\ref{thm:interval-triangle-free-extremum}, let $X$ count the edges among the three slots. Triangle-freeness implies $X\le2$ even with repetitions. The ordered pair probability and the complete-period estimate give
\[
 0\le 2-\mathbb E X
 \ll \eta+|J_y-6/\pi^2|+P/N\ll\Delta.
\]
Every bad triple contributes at least $c/N^3$ to this expectation deficit by Lemma~\ref{lem:one-even-triangle-mass}. Hence $B\ll\Delta N^3$.

Let $U\subseteq O_I$ consist of vertices divisible by no prime at most $y$, and let $V\subseteq E_I$ consist of vertices divisible by no odd prime at most $y$. Both sets have cardinality $\asymp N/\log y$, by the complete-period estimate and Mertens' product theorem. The vertices of $V$ are compatible with all odd vertices, and those of $U$ are compatible with every other vertex. For an even vertex $e$ let $B_e$ be the number of bad triples containing $e$, so $\sum_e B_e=B$. Choose $e_0\in V$ with $B_{e_0}\le B/|V|$. Set $A=\{u\in O_I:e_0u\notin E(G)\}$.

For compatible distinct vertices let $d(s,t)=1-\mathbf1_{st\in E(G)}$. On every good triple $(e,u,v)$ the relation
\[
 d(e,u)+d(e,v)+d(u,v)=1
\]
holds. For any even $e$, and odd vertices $u$ compatible with $e$, put $x(u)=d(e,u)-d(e_0,u)$. For any compatible pair $u,v$ of such odd vertices, if neither $(e,u,v)$ nor $(e_0,u,v)$ is bad, then $x(u)+x(v)=0$. If $x(u)\ne0$, take any two distinct vertices $v,w\in U\setminus\{u\}$. The three pair equations for $u,v,w$ cannot all hold, since they would force $x(u)=0$. Thus at least one of the three pairs is in a bad triple with $e$ or $e_0$.

For fixed $e$, let $D_e$ count the compatible odd vertices with $x(u)\ne0$. Counting the choices of $(u,\{v,w\})$ just described gives
\[
 D_e\binom{|U|-1}{2}\le (N+2|U|)(B_e+B_{e_0}).
\]
Indeed a bad pair containing the distinguished $u$ has at most two choices of its distinguished endpoint and at most $|U|$ choices of the third vertex, while a bad pair of auxiliary vertices has at most $N$ choices of $u$. All estimates apply for sufficiently large $N$, since $|U|\gg N/\log y$ and $P\le N/2$ imply $|U|\to\infty$ uniformly. Summing the bound gives
\[
 \sum_{e\in E_I}D_e\ll
 \frac{N}{|U|^2}\left(B+N B_{e_0}\right)
 \ll\Delta(\log y)^3N^2.
\]
These discrepancies count precisely the even--odd edges on which $G$ differs from the cut of $H_I(y)$ with sides $E_I\cup A$ and $O_I\setminus A$.

For a compatible odd pair $u,v$ the good-triple equation at $e_0$ says that at most one of $u,v$ belongs to $A$, and $uv\in E(G)$ exactly when one belongs to $A$. Hence discrepancies on odd--odd edges, and compatible pairs internal to $A$, are each bounded by $B_{e_0}\ll\Delta\log y\,N^2$. There are no even--even edges. Passing from the cut of $H_I(y)$ to $C_I(A)$ adds at most the number of deleted large-prime edges. The same deletion estimate as in Theorem~\ref{thm:interval-triangle-free-extremum} is $O(N^2/(y\log y)+N\log\log N)$, which is $O(\Delta N^2)$ here: $P\le N/2$ and the prime number theorem imply $y\ll\log N$. This proves the quantitative claims.

To see the converse, first note the uniform identity
\[
 e(C_I(A))=\frac{2N^2}{\pi^2}-2e(H_I[A])
 +O\!\left(\frac{N^2}{\log N\log\log N}\right)
 \qquad(A\subseteq O_I).
\]
Indeed, moving $A$ across the parity cut changes its size by
$\sum_{u\in A}(\deg_{H_I[O_I]}(u)-\deg_{H_I}(u,E_I))-2e(H_I[A])$.
In $H_I(y)$ for each odd $u$, compatible even and odd labels are equally numerous in every complete period, by the Chinese remainder theorem, since odd-prime compatibility is independent of parity. Removing the possible self-pair gives a difference $O(P+1)$ in the interval. Take $y=(\log N)/2$ and sum over $A$; replacing the truncated graph by $H_I$ changes the sum by at most twice the total number of large-prime edge deletions. The identity now follows from the parity-cut estimate of Theorem~\ref{thm:interval-triangle-free-extremum}.

If $\eta\to0$, take $y=\min\{(\log N)/2,\eta^{-1}\}$, interpreting $\eta^{-1}=\infty$ at zero. Then $y\to\infty$, $P/N\le N^{-1/2+o(1)}$, and $\Delta(\log y)^3\to0$. The forward implication follows. The converse follows from the uniform cut-size identity and the edit-distance assumption.
\end{proof}

\begin{corollary}[Nonuniqueness of asymptotic maximizers]\label{cor:interval-cut-nonunique}
Let $A_3=\{u\in O_I:3\mid u\}$. Both $C_I(\varnothing)$ and $C_I(A_3)$ attain the extremal triangle-free coefficient $2/\pi^2$, but their edge-edit distance is $(1/\pi^2+o(1))N^2$, uniformly in the interval.
\end{corollary}
\begin{proof}
The set $A_3$ is independent in $H_I$. The cut-size identity shows that both cuts are asymptotically extremal. Their difference consists precisely of the edges between $A_3$ and $E_I$, and those between $A_3$ and $O_I\setminus A_3$. In the truncation with $y=(\log N)/2$, the first count is
$N^2(\tfrac16)(\tfrac12)(\tfrac23)\prod_{5\le p\le y}(1-p^{-2})(1+O(P/N))$;
the second is
$N^2(\tfrac16)(\tfrac13)\prod_{5\le p\le y}(1-p^{-2})(1+O(P/N))$.
Each tends, after division by $N^2$, to $1/(2\pi^2)$. The large-prime deletion bound has order $o(N^2)$, proving the assertion.
\end{proof}

The moved set in Theorem~\ref{thm:interval-triangle-stability} has a sharp size restriction. We establish this by a second primewise coupling whose marginals are the original divisibility law on the odd vertices, rather than the edge-conditioned law. The spectral argument below is a weighted Hoffman bound on a product of disjointness operators; for related biased-measure intersection and stability theory see~\cite{Tokushige2022}. Here the probabilities are the distinct prime reciprocals, and the large-prime estimate transfers the spectral stability to arbitrary shifted intervals.

\begin{theorem}[Sharp sparse-set bound among odd interval labels]\label{thm:odd-sparse-set-stability}
For every sequence of consecutive intervals with $N\to\infty$ and sets $A\subseteq O_I$ satisfying $e(H_I[A])=o(N^2)$, one has
\[
 |A|\le N/6+o(N).
\]
If $|A|=N/6+o(N)$, then $|A\mathbin{\triangle}A_3|=o(N)$, where $A_3$ consists of the odd multiples of three. Both assertions are uniform over the starting integer.
\end{theorem}
\begin{proof}
For a cutoff $y\ge3$ use the odd primes $3\le p\le y$. On their divisibility types let $\mu_{\rm pat}$ be the product law with marginals $1/p$. Construct a pair of types independently prime by prime, giving the coordinate outcomes $(1,0),(0,1),(0,0)$ probabilities $1/p,1/p,1-2/p$. Both marginals are $\mu_{\rm pat}$. Conditional on the chosen types select odd vertices independently and uniformly in their respective type classes. The resulting reversible Markov operator $T$ on odd vertices has stationary probability $\rho(u)=\mu_{\rm pat}(S_u)/n_{S_u}$, where now $n_S$ counts odd vertices of type $S$. As before $n_S=(N/2)\mu_{\rm pat}(S)(1+O(P/N))$ and $\rho(u)=(2/N)(1+O(P/N))$.

On functions constant within types, $T$ is the tensor product of the two-state operators with eigenvalues $1$ and $-1/(p-1)$: a state containing $p$ must move to a state not containing it, while a state not containing it moves to one containing it with probability $1/(p-1)$. On functions with zero average in each type class, $T$ is zero. Its smallest eigenvalue is $-1/2$, with one-dimensional eigenspace generated by the centered indicator of $3$-divisibility. Every other nonconstant eigenvalue is at least $-1/4$; negative tensor eigenvalues other than $-1/2$ contain a factor of magnitude at most $1/4$, and all factors have magnitude at most one.

Let $f=\mathbf1_A$, $a_0=\mathbb E_\rho f$, and decompose $f=a_0+b\phi+g$ orthogonally, where $\phi$ is the unit centered indicator of $3$-divisibility. Since $f$ is an indicator, $b^2+\|g\|_\rho^2=a_0-a_0^2$. Thus the probability $Q$ that the sampled pair lies in $A$ satisfies
\[
 Q=\langle f,Tf\rangle_\rho\ge
 a_0^2-\tfrac12 b^2-\tfrac14\|g\|_\rho^2
 =\tfrac32 a_0^2-\tfrac12 a_0+\tfrac14\|g\|_\rho^2.
\]
To bound $Q$ above, compare the pair type law to independent types. At a prime occurring in one of the two slots the ratio is $(1-1/p)^{-1}$, while at a prime occurring in neither it is $(1-2/p)/(1-1/p)^2\le1$. The product of ratios is $O(\log y)$ by Mertens' theorem. After selecting vertices, each ordered compatible pair (including a possible repeated vertex of empty type) consequently has probability $O(\log y/N^2)$ if $P\le N/2$. It follows that
\[
 Q\ll \log y\bigl(e(H_I(y)[A])+N\bigr)/N^2
 \ll\log y\left(\frac{e(H_I[A])}{N^2}
     +\frac{1}{y\log y}+\frac{\log\log N}{N}\right).
\]
Choose $y\to\infty$ sufficiently slowly, with $y\le(\log N)/2$, that $\log y\,e(H_I[A])/N^2\to0$. Then $Q\to0$ and $a_0=2|A|/N+o(1)$. The spectral inequality yields $\limsup a_0\le1/3$, proving the first bound.

If additionally $|A|=N/6+o(N)$, the inequality gives $\|g\|_\rho^2\to0$. The projection $a_0+b\phi$ is exactly the conditional expectation of $f$ given $3$-divisibility. Its two values, say $b_1,b_0\in[0,1]$, are the proportions of $A$ in the divisible and nondivisible classes under $\rho$. The residual squared norm is
$\tfrac13 b_1(1-b_1)+\tfrac23 b_0(1-b_0)$, so each value approaches the set $\{0,1\}$. Their weighted mean tends to $1/3$, forcing $b_1\to1$ and $b_0\to0$ (the four binary pairs have distinct means $0,1/3,2/3,1$). Therefore the $\rho$-mass of $A\mathbin{\triangle}A_3$ tends to zero. Uniform comparability of $\rho$ with $2/N$ proves the claimed cardinality estimate.
\end{proof}

\begin{corollary}[Bipartite approximation of asymptotic maximizers]\label{cor:interval-stable-bipartition}
Every asymptotically extremal triangle-free subgraph of an interval coprimality graph is within $o(N^2)$ edge edits of a spanning bipartite subgraph whose smaller side has size between $N/3-o(N)$ and $N/2+o(N)$. If the approximating cut of Theorem~\ref{thm:interval-triangle-stability} has smaller side $N/3+o(N)$, then it is within $o(N^2)$ edge edits of $C_I(A_3)$. If its smaller side has size $N/2+o(N)$, it is within $o(N^2)$ edge edits of the parity cut.
\end{corollary}
\begin{proof}
Take the cut $C_I(A)$ from Theorem~\ref{thm:interval-triangle-stability}. Theorem~\ref{thm:odd-sparse-set-stability} bounds $|A|\le N/6+o(N)$, and its smaller side has size $N/2-|A|+O(1)$. In the first endpoint case $|A|=N/6+o(N)$, so moving $o(N)$ vertices transforms its partition to that defining $C_I(A_3)$. In the second $|A|=o(N)$, so the same holds for the parity partition. Each moved vertex affects at most $N-1$ edges.
\end{proof}
In particular the stability result applies to every consecutive prime labeling of a near-extremal triangle-free uniformly prime graph; existence of connected bipartite sequences attaining that coefficient follows from Corollary~\ref{cor:actual-upg-density}.

\section{The four-clique-free extremum and its stability}\label{nav:sec:four-clique-extremum}

The unrestricted clique-free bounds of Theorem~\ref{thm:interval-clique-free-upper} can be sharpened by prescribing the small-prime types in the clique coupling, and weighting the selected vertices. The product-edge-weight version of Tur\'an's theorem was studied by Bennett, English and Talanda-Fisher~\cite[Proposition~2.1]{BennettEnglishTalandaFisher2019}. We give the short argument used here, together with the arithmetic transfer.

\begin{lemma}[Weighted clique sampling with prescribed types]\label{lem:weighted-clique-sampling}
Fix an initial segment $\mathcal P_0$ of the primes, with next prime $q$. For $y=(\log N)/2$ and $P=\prod_{p\le y}p$, let $x_{st}$ be the proportion of the edges of $H_I(y)$ between small-prime types $s,t$ that belong to a spanning $K_{r+1}$-free subgraph $G\subseteq H_I$, for $s\cap t=\varnothing$. When $s=t=\varnothing$ count unordered edges within that type. Let $s_1,\ldots,s_k$ be pairwise disjoint small-prime types (the empty type may repeat), where $k\le q+1$, and let $w_1,\ldots,w_k>0$ be fixed vertex weights. Then
\[
 \sum_{i<j} w_iw_j x_{s_i s_j}
 \le \max_{\mathcal Q}\sum_{i<j:\,i,j\text{ in different parts of }\mathcal Q}w_iw_j
       + O(P/N),
\]
where the maximum is over partitions of the $k$ slots into at most $r$ parts. The implied constant depends only on the fixed data, not on the interval.
\end{lemma}
\begin{proof}
Apply Lemma~\ref{lem:primewise-clique-coupling} to the primes $q\le p\le y$ in the $k$ slots, keeping their prescribed small-prime types. Then choose a vertex independently and uniformly in each selected full type. If $\mu_{{\rm pat},0}(s)$ is the independent divisibility mass of small type $s$ and $J'=\prod_{q\le p\le y}(1-p^{-2})$, the probability of any ordered distinct compatible pair of vertices in slots of types $s,t$ is
$(1+O(P/N))/(N^2\mu_{{\rm pat},0}(s)\mu_{{\rm pat},0}(t)J')$.
This follows from the same relative complete-period count as in Theorem~\ref{thm:interval-triangle-free-extremum}. The count of compatible pairs is the reciprocal of this leading probability, up to relative error $O(P/N)$, for ordered pairs of the prescribed types; when $s=t=\varnothing$ it counts each distinct edge twice and excludes at most $N$ loops. It follows that the expected indicator of an edge of $G$ between the two slots is $x_{st}+O(P/N)$.

For each realization, the graph on the slots is $K_{r+1}$-free, even when some selected vertices coincide. Its edge weight is $\sum_{ij\in E}w_iw_j$. A maximum-weight $K_{r+1}$-free graph on weighted slots can be taken complete multipartite with at most $r$ classes. To see this, choose a maximizer with the fewest classes of vertices having identical open neighborhoods. Such classes are independent, and between classes the bipartite graph is either complete or empty. If two classes have no edges between them, replace all the vertices of one by twins of a vertex of the other, keeping their individual weights. This preserves clique-freeness. The change in objective is the total weight of the replaced class times the difference of the weighted neighborhood sums. An unequal pair would permit an improvement; in the equal case the replacement merges the classes without splitting any others, contradicting the choice. Thus all distinct classes are joined. The clique restriction bounds their number by $r$. Taking expectations proves the lemma.
\end{proof}

For the remainder of this subsection set $\mathcal P_0=\{2,3,5,7\}$. Represent its subsets by the integers $0,\ldots,15$, with the binary bits $1,2,4,8$ corresponding respectively to $2,3,5,7$. In formulas such as $s\cap t=\varnothing$ we identify the integers with their subsets. Let $C_I^{(3)}$ be the spanning three-part cut of $H_I$ with parts
\[
 E_I,\qquad R_I=\{u\in I:\gcd(u,210)=1\},
 \qquad O_I\setminus R_I.
\]
The corresponding coloring of the small types puts the odd-numbered type codes in the first class, $0$ in the second, and the positive even-numbered codes in the third. Here code parity is not label parity: an odd code indicates an even label.

\begin{theorem}[Sharp four-clique-free interval extremum]\label{thm:interval-k4-exact}
Uniformly in the starting integer of an interval $I$ of length $N$,
\[
 \operatorname{ex}(H_I,K_4)=\frac{83}{32\pi^2}N^2+
 O\!\left(\frac{N^2}{\log N\log\log N}\right).
\]
The maximum three-part cut has the same asymptotic formula, attained to the stated precision by $C_I^{(3)}$. In particular every $K_4$-free uniformly prime graph of order $N$ has the corresponding upper bound.
\end{theorem}
\begin{proof}
Write $\mathcal D=\{(s,t):0\le s\le t\le15,\ s\cap t=\varnothing\}$, and $x^*_{st}=1$ when the two codes have different prescribed colors and $0$ otherwise. Let
\[
 W_{st}=3(2-\mathbf1_{s=t})\prod_{p\in\mathcal P_0}
 \frac{\mathbf1_{p\in s\cup t}+(p-1)\mathbf1_{p\notin s\cup t}}{p+1}.
\]
The independent divisibility law conditioned on compatibility has the single-prime pair probabilities $1/(p+1)$ for each of the two one-occupied states, and $(p-1)/(p+1)$ for the unoccupied state. Thus $\sum_{\mathcal D}W_{st}=3$, and complete-period counting gives, with $x_{st}$ of Lemma~\ref{lem:weighted-clique-sampling},
\[
 \pi^2 e(G)/N^2
   =\sum_{\mathcal D} W_{st}x_{st}+O(\delta_N),
 \qquad \delta_N=\frac1{\log N\log\log N}.
\]
Indeed the total truncated pair mass is $J_y=\prod_{p\le y}(1-p^{-2})=6/\pi^2+O(\delta_N)$, and the relative type-count error is $O(P/N)=o(\delta_N)$; the only possible same-type correction is the $O(N)$ loop count. The same count, followed by the large-prime deletion estimate, evaluates the prescribed cut with $x^*$.

We first compute the cut coefficient. All even--odd edges contribute $2/\pi^2$ to $e(C_I^{(3)})/N^2$. Among coprime odd--odd pairs, the conditional probability that a given endpoint has none of the prime factors $3,5,7$ is $(3/4)(5/6)(7/8)=35/64$. The probability that neither endpoint has one is $(2/4)(4/6)(6/8)=1/4$. Hence the probability of exactly one endpoint having none is $2(35/64-1/4)=19/32$. The odd--odd host edge coefficient is $1/\pi^2$, so
\[
 \sum_{\mathcal D}W_{st}x^*_{st}=2+19/32=83/32.
\]
The cut therefore gives the required lower bound.

For the upper bound we use the following finite collection of weighted clique inequalities. Each row prescribes twelve slots: $d$ of type $0$ with weight $1$, one even-label type $s$ with weight $b$, and the indicated odd-label types $T$ with the respective weights $\mathbf c$. In every row the nonempty types are pairwise disjoint. Since the next prime is $11$, all rows are permitted by Lemma~\ref{lem:weighted-clique-sampling}. The last two columns are a positive integer multiplier $m$ and the weighted three-part Tur\'an value $L$.
\[
\begin{array}{c|r|r|r|c|c|r|r}
 j&d&s&b&T&\mathbf c&m&L\\\hline
 1&9&1&11&(2,4)&(7,3)&2&299\\
 2&8&1&8&(2,4,8)&(4,3,2)&16&208\\
 3&8&1&8&(2,4,8)&(5,2,2)&21&208\\
 4&9&1&11&(2,8)&(7,1)&1&259\\
 5&9&1&8&(2,12)&(4,4)&2&208\\
 6&9&1&8&(2,12)&(5,3)&4&208\\
 7&9&1&8&(4,10)&(3,5)&2&208\\
 8&9&1&9&(4,10)&(2,6)&5&225\\
 9&9&1&8&(6,8)&(8,1)&1&225\\
 10&9&1&9&(6,8)&(8,2)&4&261\\
 11&9&1&10&(6,8)&(9,1)&2&280\\
 12&10&1&9&(14)&(9)&1&261\\
 13&9&5&11&(2,8)&(8,2)&1&299\\
 14&9&9&10&(2,4)&(5,3)&5&242\\
 15&9&9&10&(2,4)&(7,3)&1&280
\end{array}
\]
To verify $L$, put $c=\sum_i c_i$. Our prescribed three colors have aggregate weights $d,b,c$, and $L=db+dc+bc$. Maximizing cross weight is equivalent to minimizing the sum of the three squared aggregate weights, for a fixed total. In rows other than $1,4,13,14$ the three integer weights differ by at most one, so their squared sum is minimal. In the four exceptional rows the single even slot has weight $b$ greater than the average of the three aggregate weights. In any partition the part containing that slot has weight at least $b$, and the least squared sum for that integer constraint occurs with this part of size $b$ and the other two weights differing by at most one. (Moving one unit from a larger to a smaller integer weight decreases the sum of squares whenever their difference is at least two.) The displayed partition has those weights in all four rows. This proves the claimed maxima without a search over graphs.

Let $a^{(j)}_{st}$ be the sum of weight products of slot pairs of types $s,t$ in row $j$, and let $B_{st}=\sum_j m_j a^{(j)}_{st}$. Thus a pair of distinct nonempty types present has coefficient equal to the product of their weights, the pair $(0,t)$ has coefficient $d$ times the weight of $t$, and $(0,0)$ has coefficient $\binom d2$. All other coefficients vanish. By the sampling lemma
\[
 \sum_{\mathcal D}a^{(j)}_{st}x_{st}\le L_j+O(P/N),
 \qquad
 \sum_{\mathcal D}a^{(j)}_{st}x^*_{st}=L_j .
\]
The needed column-wise comparisons are $B_{st}\ge8640W_{st}$ on the uncut pairs and $B_{st}\le8640W_{st}$ on the cut pairs. For explicit verification, the uncut pairs have the following complete list of values:
\[
\begin{array}{c|rrrrrrr}
(s,t)&(0,0)&(2,4)&(2,8)&(2,12)&(4,8)&(4,10)&(6,8)\\\hline
8640W_{st}&2160&540&360&90&180&90&90\\
B_{st}&2161&540&361&92&180&90&90
\end{array}
\]
For cut pairs with $B_{st}>0$ the differences $8640W_{st}-B_{st}$ are:
\[
\begin{array}{c|rrrrrrrrrr}
 t\ (s=0)&1&2&4&5&6&8&9&10&12&14\\\hline
 \text{difference}&8&7&0&981&18&2&180&0&0&0
\end{array}
\]
\[
\begin{array}{c|rrrrrrr}
 t\ (s=1)&2&4&6&8&10&12&14\\\hline
 \text{difference}&353&156&8&17&10&20&9
\end{array}
\qquad
\begin{array}{c|rrrr}
 (s,t)&(2,5)&(2,9)&(4,9)&(5,8)\\\hline
 \text{difference}&452&40&0&158
\end{array}
\]
Every remaining cut pair has $B_{st}=0$ and $W_{st}>0$. These are integer checks using the row table and the product formula for $W$.

Now $0\le x_{st}\le1$. On cut pairs $x^*_{st}-x_{st}\ge0$ and on uncut pairs it is nonpositive. Hence
\[
 8640\sum_{\mathcal D} W_{st}(x^*_{st}-x_{st})
 \ \ge\ \sum_{\mathcal D} B_{st}(x^*_{st}-x_{st})
 =\sum_j m_j\Bigl(L_j-\sum_{\mathcal D}a^{(j)}_{st}x_{st}\Bigr)
 \ \ge -O(P/N).
\]
This proves the sharp upper bound since $P/N=o(\delta_N)$. The prescribed cut is $K_4$-free and is a three-part cut, giving both extremal equalities. The uniformly prime assertion follows from any consecutive prime labeling.
\end{proof}

\begin{theorem}[Linear stability of the four-clique-free extremum]\label{thm:interval-k4-stability}
Let $G\subseteq H_I$ be spanning and $K_4$-free and put
$\eta=\max\{0,83/(32\pi^2)-e(G)/N^2\}$. Then, uniformly in $I$,
\[
 d_\triangle(G,C_I^{(3)})
 \ll \left(\eta+\frac{1}{\log N\log\log N}\right)N^2.
\]
In particular the prescribed three-part cut is the unique asymptotic extremizer up to $o(N^2)$ edge edits. Conversely, a $K_4$-free subgraph within $o(N^2)$ edge edits of that cut is asymptotically extremal.
\end{theorem}
\begin{proof}
Use the notation and the integer comparisons in Theorem~\ref{thm:interval-k4-exact}. Put $z_{st}=x^*_{st}-x_{st}$ and $D_N=\eta+\delta_N$. Each row deficit $\sum_{\mathcal D}a^{(j)}_{st} z_{st}$ is bounded below by $-O(P/N)$. Also $\sum W_{st}z_{st}=O(D_N)$ from the host count. Decompose the latter sum multiplied by $8640$ as
\[
 8640\sum W_{st}z_{st}
  =\sum_j m_j\sum a^{(j)}_{st}z_{st}
   +\sum(8640W_{st}-B_{st})z_{st}.
\]
Each term in the last sum is nonnegative, while the row deficits have the stated lower bounds and every multiplier is positive. It follows that every row deficit is $O(D_N)$ in absolute value, and $z_{st}=O(D_N)$ wherever the column comparison is strict.

The only remaining coordinates are
\[
 (0,4),(0,10),(0,12),(0,14),(2,4),(4,8),(4,9),(4,10),(6,8).
\]
They are also determined by the row equations, up to $O(D_N)$. Indeed rows $1,2,3$ restricted to the three coordinates $(0,4),(2,4),(4,8)$ have coefficient matrix
$\left(\begin{smallmatrix}27&21&0\\24&12&6\\16&10&4\end{smallmatrix}\right)$
of determinant $-324$. Hence these three coordinates are $O(D_N)$. Then rows $7,8$ restricted to $(0,10),(4,10)$ have matrix
$\left(\begin{smallmatrix}45&15\\54&12\end{smallmatrix}\right)$
of determinant $-270$. Rows $5,12,9,14$, after substituting the coordinates already bounded, have respective single remaining coordinates $(0,12),(0,14),(6,8),(4,9)$ with coefficients $36,90,8,30$. This proves $|z_{st}|\ll D_N$ for every compatible type pair.

For the cut in $H_I(y)$, the number of edge discrepancies in type pair $(s,t)$ is exactly $|z_{st}|$ times the number of compatible host edges of that pair. Summing bounds the edit distance by $O(D_NN^2)$. Passing to the prescribed cut in the true host deletes at most $O(\delta_N N^2)$ edges by the large-prime estimate. This proves the linear bound. The converse is immediate from the cut's edge count.
\end{proof}
The coefficient $83/(32\pi^2)=0.2628\ldots$ improves the unrestricted four-clique-free UPG bound in Theorem~\ref{thm:interval-clique-free-upper}. In contrast with the triangle-free extremum, the arithmetic three-part cut is asymptotically rigid. These assertions concern the interval hosts. The separate UPG sharpness follows from the transfer theorem below.

\section{General arithmetic Tur\'an densities and the large-clique limit}\label{nav:sec:arithmetic-turan}

For $r\ge2$, let $M_r(H)$ be the maximum number of edges in an $r$-part cut of $H$, with empty parts permitted. Equivalently this is the maximum size of an $r$-colorable spanning subgraph. We give a finite rational description of the limiting extremal coefficients, and then determine their large-$r$ behavior.

Fix a prime cutoff $y\ge2$, put $\mathcal P=\{p:p\le y\}$, and set
\[
 \mu_{\rm pat}(S)=\prod_{p\in S}p^{-1}\prod_{p\in\mathcal P\setminus S}(1-p^{-1}),
 \qquad J_y=\prod_{p\le y}(1-p^{-2}).
\]
Define the following finite optimization. For each integer $1\le k\le r$, use one vertex for every nonempty $S\subseteq\mathcal P$, together with $k$ further vertices $0_1,\ldots,0_k$. Give the nonempty-type vertices their fixed weights $\mu_{\rm pat}(S)$, and the zero vertices weights $x_i\ge0$ with $\sum_i x_i=\mu_{\rm pat}(\varnothing)$. Permit edges between distinct nonempty types only if they are disjoint, permit any edge from a zero vertex to a nonempty type, and require all distinct zero vertices to be adjacent. Let $F_r(y)$ be the maximum, over $K_{r+1}$-free graphs $Q$ on this finite vertex set and all indicated weights and $k$, of the weighted edge sum $\sum_{uv\in E(Q)}w_uw_v$. Let $L_r(y)$ be the same maximum with $Q$ required to be $r$-colorable. A zero-mass vertex may be discarded. The two optimizations are finite rational problems: for a fixed $Q$, if $b_i=\sum_{S\ne\varnothing,\,0_iS\in E(Q)}\mu_{\rm pat}(S)$, the objective depending on $x$ is, up to a constant,
\[
 \sum_i b_ix_i+\frac12\left(\mu_{\rm pat}(\varnothing)^2-\sum_i x_i^2\right).
\]
Its maximum over the simplex has $x_i=\max\{0,b_i-\lambda\}$, where $\lambda$ is chosen to give the prescribed sum. This follows by the first-order condition, or by transferring weight between two unequal derivatives. Sorting the rational $b_i$ and testing the positive-coordinate set gives rational $\lambda$ and rational maximum.

\begin{lemma}[Finite-type reduction of clique-free and cut extrema]\label{lem:interval-finite-turan}
For $P_y=\prod_{p\le y}p\le N/2$, uniformly over intervals $I$ of order $N$,
\[
 \operatorname{ex}(H_I(y),K_{r+1})=F_r(y)N^2+O((P_y+r)N),
 \qquad
 M_r(H_I(y))=L_r(y)N^2+O((P_y+r)N).
\]
The constants in these error bounds can be taken absolute.
\end{lemma}
\begin{proof}
The truncated host is a blow-up of the disjointness graph on the types: nonempty type classes are independent, two distinct classes are completely joined if their types are disjoint, and the empty-type class is a clique completely joined to all nonempty types.

Consider first a maximum $K_{r+1}$-free spanning subgraph. Within each nonempty type, replace all vertices by twins of a vertex of maximum degree in the current graph among that class. This does not decrease the size, preserves clique-freeness (a clique can use at most one of the twins), and uses only permitted host edges. Carry this out successively; the earlier independent twin classes remain twin classes, since the new neighbors of a class are assigned uniformly. Thus each nonempty type may be treated as a single independent twin class.

Among maxima with this property, choose one having the fewest classes of vertices in the empty type with identical open neighborhoods in the entire graph. If two such distinct classes have no edges between them, their degrees are constant within each class. Replacing all vertices of one class by twins of a representative of the other is permitted by the host. Unequal degrees would improve the edge count in one direction, and equal degrees permit merging the two classes without splitting any others or changing the edge count. This contradicts minimality. Thus the empty-type classes are pairwise completely joined, so there are at most $r$ of them. The quotient by all those classes and the nonempty types is one of the graphs $Q$ described above. All its nonempty classes have their full type counts; the empty type may split among the zero vertices.

The same argument applies to a maximum $r$-colorable subgraph. Cloning a vertex or an independent class preserves $r$-colorability, by giving the clones the color of their representative while retaining the other colors. A graph with a partition into independent twin classes is $r$-colorable if and only if its quotient is: one direction follows by taking representatives, the other by extending their colors to the classes. Hence the appropriate quotient optimization is $L_r(y)$.

For every type $S$, its multiplicity $n_S$ in $I$ satisfies
$|n_S/N-\mu_{\rm pat}(S)|\le(P_y/N)\mu_{\rm pat}(S)$ by complete-period counting. In particular all types occur. For the upper bound, if the empty-type class has been split into integer sizes $n_i$, put $x_i=\mu_{\rm pat}(\varnothing)n_i/n_\varnothing$. The total absolute difference of the normalized class sizes and their stipulated weights is at most $P_y/N$. For the lower bound, take an optimizing $Q$ and weights. Keep the full nonempty type classes, and split the empty type into integer sizes approximating the proportions $x_i/\mu_{\rm pat}(\varnothing)$, with total rounding error at most $2r$. Join the classes as in $Q$; delete unused zero vertices. The total absolute difference is now at most $(P_y+2r)/N$. For any nonnegative vectors $a,b$ of total mass at most one, the change in the weighted edge sum is bounded by
\[
 \frac12\sum_{u,v}|a_ua_v-b_ub_v|
 \le\frac12\sum_{u,v}\bigl(a_u|a_v-b_v|+b_v|a_u-b_u|\bigr)
 \le\|a-b\|_1.
\]
The factor one half accounts for the two orientations of each edge. Multiplying by $N^2$ gives both estimates, with no dependence on the number of small-prime types.
\end{proof}

\begin{theorem}[Uniform arithmetic Tur\'an coefficients]\label{thm:arithmetic-turan-limit}
For each integer $r\ge2$ there are constants $f_r$ and $l_r$ such that, uniformly in $r$ and the initial integer of $I$,
\[
\begin{aligned}
 \operatorname{ex}(H_I,K_{r+1})&=f_rN^2+O\!\left(\frac{N^2}{\log N\log\log N}+rN\right),\\
 M_r(H_I)&=l_rN^2+O\!\left(\frac{N^2}{\log N\log\log N}+rN\right).
\end{aligned}
\]
They are specified by nested, effectively computable bounds
\[
 \frac{6 F_r(y)}{\pi^2 J_y}\le f_r\le F_r(y),
 \qquad
 \frac{6 L_r(y)}{\pi^2 J_y}\le l_r\le L_r(y),
\]
whose gaps are $O(1/(y\log y))$. The upper endpoints are nonincreasing, the lower endpoints are nondecreasing, and both endpoints converge to the respective constants. In particular
\[
 f_r=\frac{6}{\pi^2}\sup_{y\ge2}\frac{F_r(y)}{J_y},
 \qquad
 l_r=\frac{6}{\pi^2}\sup_{y\ge2}\frac{L_r(y)}{J_y}.
\]
\end{theorem}
\begin{proof}
For fixed cutoffs $z\ge y$, the truncated graphs are nested, and Lemma~\ref{lem:interval-finite-turan}, with $N\to\infty$, gives $F_r(z)\le F_r(y)$ and $L_r(z)\le L_r(y)$. A reverse comparison after normalization is obtained as follows. Realize a maximizing quotient at cutoff $y$ in consecutive intervals. Keep every nonempty old type intact. Divide the empty old type according to which of $k$ consecutive interval blocks contains its label, where the blocks have relative lengths $x_i/\mu_{\rm pat}(\varnothing)$; omit zero-length blocks. For fixed $y,z$ choose block lengths differing from their prescribed proportions times $N$ by $O(r)$, with total $N$. If $w_v$ is the weight of an old quotient vertex and $T$ is a divisibility type on primes in $(y,z]$, the number of its labels with new type $T$ is $Nw_v\nu(T)+O_{y,z,r}(1)$, where $\nu(T)$ is the independent Bernoulli divisibility mass on the new primes. For a nonempty old type this follows by counting the full old and new type modulo $P_z$ over the whole interval. For an empty-type class, the same count is over its designated block of length $Nw_v/\mu_{\rm pat}(\varnothing)+O(r)$, and the factor $\mu_{\rm pat}(\varnothing)$ cancels. The count is uniform in the start. Between distinct classes joined by $Q$, requiring compatibility at the new primes reduces the leading edge count by the factor $J_z/J_y$. Indeed for a pair of independent labels in their stipulated old classes the additional prime conditions are independent, with probability $1-1/p^2$ for each new prime. All counted pairs are between different classes. The counts have errors $O_{y,z,r}(N)$, uniformly over initial integers, by complete-period counting. Retain just the edges compatible at the new primes. This preserves clique-freeness or colorability and yields
\[
 F_r(z)\ge (J_z/J_y)F_r(y),\qquad
 L_r(z)\ge (J_z/J_y)L_r(y).
\]
Thus the unnormalized quantities decrease and the normalized ones increase.

Let $f_r$ and $l_r$ be the limits of the decreasing bounded nonnegative quantities. These inequalities and $J_z\to6/\pi^2$ give the claimed nested bounds and supremum formulas. Their gaps are bounded by
$\tfrac12(1-\prod_{p>y}(1-p^{-2}))=O(1/(y\log y))$
using the prime number theorem; the exact products and rational finite optimizations determine the constants to any requested accuracy. Finally take $y=(\log N)/2$ in Lemma~\ref{lem:interval-finite-turan}. The number of edges removed on passing from $H_I(y)$ to the actual host is at most $O(N^2/(\log N\log\log N))$ as in Theorem~\ref{thm:interval-triangle-free-extremum} (deleting edges preserves the forbidden-clique and coloring conditions). Together with $P_y=N^{1/2+o(1)}$ and the gap bound, the absolute error in Lemma~\ref{lem:interval-finite-turan} yields the asserted error with absolute implied constant, including the rounding term $rN$.
\end{proof}
The exact values $f_2=l_2=2/\pi^2$ and $f_3=l_3=83/(32\pi^2)$ were established above. The finite description does not assert that the two constants agree for every $r$, nor does it provide a closed form in the remaining cases.

\subsection{A sharper finite arithmetic Tur\'an reduction}

The requirement that all sampled slots form a compatible clique can be relaxed: it suffices that slots joined in a prescribed auxiliary graph be compatible. Coloring that graph permits simultaneous sampling of all the small-prime types, rather than a single disjoint collection. This yields a more accurate finite approximation to the limiting coefficients.

\begin{theorem}[Color-coupled finite extremal bounds]\label{thm:color-coupled-turan}
Let $y\ge2$, let $m=\pi(y)$, and let $q$ be the least prime greater than $y$. Set
\[
 d=q+1-m,\qquad \beta=\frac{d}{d-1},\qquad
 u=\mu_{\rm pat}(\varnothing)=\prod_{p\le y}(1-1/p).
\]
Here $d\ge2$. Define $U_r(y)$ by the finite optimization for $F_r(y)$, but require each empty-type weight to be an integer multiple of $u/d$, and multiply the weight of each edge between two empty-type vertices by $\beta$. Define $V_r(y)$ in the same manner using the $r$-colorable optimization for $L_r(y)$. In particular both new optimizations are finite rational problems. Then, for every integer $r\ge2$,
\[
 \frac{6F_r(y)}{\pi^2J_y}\le f_r\le\frac{6U_r(y)}{\pi^2J_y},
 \qquad
 \frac{6L_r(y)}{\pi^2J_y}\le l_r\le\frac{6V_r(y)}{\pi^2J_y}.
\]
Moreover, with $h=\min(r,d)$,
\begin{equation}\label{eq:color-coupled-gap}
 \begin{split}
 0\le U_r(y)-F_r(y)&\le\frac{u^2}{2(d-1)}\left(1-\frac1h\right),\\
 0\le V_r(y)-L_r(y)&\le\frac{u^2}{2(d-1)}\left(1-\frac1h\right).
 \end{split}
\end{equation}
Consequently the normalized brackets have width $O(1/(y(\log y)^2))$ as $y\to\infty$, uniformly in $r$, improving the approximation width in Theorem~\ref{thm:arithmetic-turan-limit}. The upper endpoints may also be intersected with the earlier upper bounds.
\end{theorem}
\begin{proof}
\emph{The finite sample.}
Use one slot for each nonempty type $s\subseteq\{p:p\le y\}$ with weight $\mu_{\rm pat}(s)$, together with $d$ empty slots of weight $u/d$. Join slots if their small-prime types are disjoint, including every pair of distinct empty slots. The graph of permissible pairs admits a proper coloring with $m+d=q+1$ colors: give each nonempty slot the color of its least prime, and give each empty slot a separate color. For every prime $p>y$, choose each one of these $q+1$ colors with probability $1/(p+1)$, and choose no color with the remaining probability. This is a probability distribution since $p\ge q$. Make the choices independently for different primes. Declare all slots of the chosen color occupied at $p$, and all others unoccupied. For every permissible pair the two slots have different colors, so their tail-prime states are compatible, with probabilities
\[
 (0,0):\frac{p-1}{p+1},\qquad
 (1,0),(0,1):\frac1{p+1}\quad\text{each}.
\]
These are the same probabilities as in the compatible-pair law of Lemma~\ref{lem:primewise-clique-coupling}. In particular the marginal law for each permissible pair is correct even though the entire sample need not be a clique.

Let $I$ be an interval of length $N$, and take $Y=(\log N)/2$, eventually larger than the fixed cutoff $y$. Carry out the color choices for $y<p\le Y$. Conditional on each slot's full prime type up to $Y$, choose independently a label from that type in $I$. All such types have positive multiplicity for sufficiently large $N$. If $G\subseteq H_I$ is $K_{r+1}$-free, place an edge on a permissible pair of slots when their selected labels form an edge of $G$. The sampled graph is $K_{r+1}$-free: a clique in it would select distinct labels constituting a clique in $G$. If $G$ is $r$-colorable, the sampled graph is likewise $r$-colorable.

For disjoint small types $s,t$, let $x_{st}$ be the proportion of the truncated host edges of $H_I(Y)$ between those types that belong to $G$, as in Lemma~\ref{lem:weighted-clique-sampling}. For $s=t=\varnothing$ take unordered pairs of distinct labels. The preceding pair law and the complete-period count used in that lemma show that the edge probability of each permissible pair in the sample is
\[
 x_{st}+O_y(P_Y/N),\qquad P_Y=\prod_{p\le Y}p.
\]
Indeed the full types of the pair have probability proportional to the product of their independent divisibility masses restricted to compatible pairs; conditional selection within each full type cancels those two masses up to relative error $O(P_Y/N)$. For repeated empty slots each ordered pair of distinct labels has this same leading probability; the diagonal selections cannot contribute an edge, and affect the comparison by $O_y(P_Y/N)$. Thus the argument depends only on the one-pair distribution, not on independence between different sampled pairs.

Use product edge weights on the sample, except that pairs of empty slots receive weight $\beta(u/d)^2$. Their total possible weight is
\[
 \binom d2\beta(u/d)^2=u^2/2.
\]
The factor $\beta$ exactly restores the empty--empty pair mass. The expected total edge weight is therefore
\[
 \sum_{\substack{s<t\\s\cap t=\varnothing}}
       \mu_{\rm pat}(s)\mu_{\rm pat}(t)x_{st}
       +\frac{u^2}{2}x_{00}+O_y(P_Y/N),
\]
where the sum includes the empty type when paired with a nonempty type. Complete-period counting of the pairs in the full truncated host gives
\[
 \frac{e(G)}{N^2}=\frac{J_Y}{J_y}
 \left(\sum_{\substack{s<t\\s\cap t=\varnothing}}
 \mu_{\rm pat}(s)\mu_{\rm pat}(t)x_{st}
 +\frac{u^2}{2}x_{00}\right)+O_y(P_Y/N).
\]
This identity counts the edges of $G$ using their proportions in the truncated host; $G$ need not contain all the truncated compatible edges. The diagonal correction is $O(1/N)$.

\emph{The sample optimum.}
Among maximum-weight permitted $K_{r+1}$-free graphs on these slots, choose one with the fewest twin classes within the empty slots. If two such classes are nonadjacent, clone a representative of one class onto every vertex of the other. This is permitted by the small-type host, and preserves clique-freeness. The edges from an empty slot to nonempty slots have the same prescribed weights for every empty slot; the weights between distinct empty slots are also constant. Hence the change is the size of the replaced class times the difference in the weighted degrees of the two representatives, as in the proof of Lemma~\ref{lem:interval-finite-turan}. Both directions of replacement are permissible. If the degrees differ, one direction would improve the objective, and if they agree, the replacement merges the classes without splitting other empty twin classes. Thus all distinct empty twin classes in the chosen maximum are completely joined. There are at most $r$ such classes. The same argument works with $r$-colorability in place of clique-freeness, since cloning independent twins preserves the coloring condition.

If these classes have sizes $a_i$ with $\sum_i a_i=d$, their quotient weights are $a_i u/d$. Edges between different empty classes have exactly the tilted weight prescribed in the theorem, and all other edges have the usual weight product. Conversely, any such quotient with weights that are integer multiples of $u/d$ can be realized by replacing its empty-type vertices by independent classes of the corresponding number of slots. The two maximum sample weights are therefore precisely $U_r(y)$ and $V_r(y)$. The sampled edge count estimates above imply
\[
 \frac{e(G)}{N^2}\le\frac{J_Y}{J_y}U_r(y)+O_y(P_Y/N)
\]
in the clique-free case, with the analogous inequality for $V_r(y)$ in the colorable case. Letting $N\to\infty$ and using Theorem~\ref{thm:arithmetic-turan-limit} proves the new upper bounds. The lower bounds are those of that theorem.

\emph{The width.}
Alternatively, $U_r(y)\ge F_r(y)$ follows directly by taking an optimal weighted quotient for $F_r(y)$, with empty weights $x_i$ summing to $u$, and independently assigning each of $d$ empty slots to class $i$ with probability $x_i/u$. Join the resulting classes according to the optimal quotient. The expected total weight of the mixed edges agrees with its original value, and that of an edge between empty classes $i,j$ is
$\beta(u/d)^2 d(d-1)x_ix_j/u^2=x_ix_j$. Thus some sample has at least the original weight; the colorable case is identical.

For any quotient attaining $U_r(y)$, removing the tilt yields a feasible quotient for $F_r(y)$. Its tilted gain is
\[
 (\beta-1)\sum_{i<j}x_ix_j
 =\frac{u^2-\sum_i x_i^2}{2(d-1)}
 \le\frac{u^2}{2(d-1)}\left(1-\frac1h\right),
\]
since at most $h=\min(r,d)$ weights are positive. This proves \eqref{eq:color-coupled-gap} and the analogous bound for $V_r(y)$. Finally $q\sim y$, $m=o(y)$ and $u\sim e^{-\gamma}/\log y$ by the prime number and Mertens product theorems, while $J_y\ge6/\pi^2$. The normalized width claim follows, including uniformity in $r$.
\end{proof}

The new bounds provide a finite saturation criterion: if $U_r(y)=F_r(y)$ (respectively $V_r(y)=L_r(y)$), then the corresponding normalized coefficient is exact, not merely an approximation. For example, at $y=2$ one has $d=3$, $u=1/2$, $\beta=3/2$, and $F_2(2)=L_2(2)=1/4$. There is only one nonempty type; after symmetrizing the empty slots, a triangle-free quotient has at most three vertices and is bipartite. In a cut let $x$ be the total weight of the empty vertices in the color of the nonempty type. Its tilted objective is
\[
 \tfrac12(\tfrac12-x)+\tfrac32 x(\tfrac12-x)
 =\tfrac14+x(\tfrac14-\tfrac32 x)\le\tfrac14,
\]
because $x$ is a nonnegative multiple of $1/6$. Hence the saturation test recovers $f_2=l_2=2/\pi^2$.

\begin{theorem}[Sharp large-clique arithmetic Tur\'an law]\label{thm:arithmetic-turan-large-r}
As $r\to\infty$, where $\gamma$ is Euler's constant,
\[
 \frac{3}{\pi^2}-f_r\sim\frac{3}{\pi^2}-l_r
 \sim\frac{e^{-2\gamma}}{2r(\log r)^2}.
\]
In addition, if $r=r_N\to\infty$ with $r\log r=o(\log N)$, then uniformly over the starting integer of $I$,
\[
 e(H_I)-\operatorname{ex}(H_I,K_{r+1})
 \sim e(H_I)-M_r(H_I)
 \sim \frac{e^{-2\gamma}N^2}{2r(\log r)^2}.
\]
\end{theorem}
\begin{proof}
For the necessary edge loss, take $k=\lceil r\log r\rceil$. In the notation of Theorem~\ref{thm:interval-clique-free-upper}, $v_k\sim e^{-\gamma}/\log r$ by Mertens' product theorem and $J_k\to1$. If the balanced $r$ parts of $k$ slots have sizes $a_i$, the missing fraction is
\[
 1-\frac{t_r(k)}{\binom k2}
 =\frac{\sum_{i=1}^r a_i(a_i-1)}{k(k-1)}
 \sim\frac1r,
\]
since $k/r\to\infty$. The resulting interval upper bound, first sending $N\to\infty$ for each $r$, shows that $3/\pi^2-f_r$ is at least $(1+o(1))e^{-2\gamma}/(2r(\log r)^2)$.

For a matching cut, let $s=\lfloor r/\log r\rfloor$. Assign each label divisible by one of the first $s$ primes to the part corresponding to its least such prime. Every such part is independent. Arbitrarily and independently assign each remaining (rough) vertex to one of the remaining $r-s$ parts, with equal probabilities. The only lost host edges have both endpoints rough, and each such edge is lost with probability $1/(r-s)$. Hence a deterministic cut loses at most $e(H_I[R])/(r-s)$, where $R$ is this rough set. Its density is $v=\prod_{p\le p_s}(1-p^{-1})$ and its induced host edge count is $(1+o_N(1))v^2N^2\prod_{p>p_s}(1-p^{-2})/2$ for fixed $r$ by the CRT and large-prime deletion estimate. The prime number theorem gives $p_s\sim r$ and Mertens' theorem gives $v\sim e^{-\gamma}/\log r$. Since $s=o(r)$, this proves $3/\pi^2-l_r\le(1+o(1))e^{-2\gamma}/(2r(\log r)^2)$. The inequality $l_r\le f_r$ completes the first assertion.

For the simultaneous regime take $y=(\log N)/2$ and $P=P_y$. Now $k-1\le y$ eventually, so the restricted-prime coupling used in the proof of Theorem~\ref{thm:interval-clique-free-upper} can be applied with its varying number $k$ of slots and restricted set $R'$ avoiding primes $p<k-1$. The relative count of every admissible full type is $1+O(P/N)$ with an absolute constant. The expected edge count per slot pair is therefore $2e(G[R'])/(v_k^2 J_{k,y}N^2)$ times $1+O(P/N)$, where $J_{k,y}=\prod_{k-1\le p\le y}(1-p^{-2})$. Summing over the $\binom k2$ identical pair laws and dividing by that number gives
\[
 e(G[R'])\le
 \frac{t_r(k)}{\binom k2}\frac{v_k^2 J_{k,y}N^2}{2}(1+O(P/N)).
\]
The count of actual host edges within $R'$ is at least $v_k^2 J_{k,y}N^2/2-O(PN+N^2/(y\log y)+N\log\log N)$, by complete-period counting and subtraction of all possible large-prime conflicts. Consequently the whole host loses at least the predicted missing fraction of its edges in $R'$ (with these errors). Because $r\log r=o(\log N)$ implies $r(\log r)^2=o(\log N\log\log N)$, all errors are $o(N^2/(r(\log r)^2))$. Also $J_{k,y}\to1$. This proves the simultaneous lower bound on the lost edges.

The preceding rough-set cut remains valid with varying $s$, and $p_s\le y$ eventually. Its rough host edge count is bounded above by the truncated count $v^2N^2(1+O(P/N))/2+O(N)$, without subtracting any tail edges. Dividing by $r-s$ gives the matching upper bound. Both estimates are uniform in the interval, as asserted.
\end{proof}
The large-clique loss is thus asymptotically a factor of order $(\log r)^2$ smaller than the loss from an ordinary random $r$-partition of the entire coprimality host. This theorem concerns the auxiliary host extrema. The transfer construction below realizes their limiting coefficients with a uniform additive error. Corollary~\ref{cor:upg-growing-clique} specifies when this error is smaller than the clique loss.

\begin{theorem}[Bounds for the five-clique-free coefficient]\label{thm:interval-k5-bracket}
The constants for four-part cuts and $K_5$-free subgraphs satisfy
\[
 \frac{38623373}{13934592\pi^2}
 \le l_4\le f_4
 \le\frac{277753997701}{10^{11}\pi^2}.
\]
The lower coefficient is attained by the four-part cut separating even labels, odd multiples of $3$, odd labels not divisible by $3$ but divisible by some prime in $\{5,7,11,13,17,19,23\}$, and the remaining odd labels. This cut is optimal within the family of cuts of this form with an arbitrary finite set of primes at least $5$ in the third part.
\end{theorem}
\begin{proof}
For a finite set $S$ of primes at least $5$, write
$A_S=\prod_{p\in S}p/(p+1)$ and $B_S=\prod_{p\in S}(p-1)/(p+1)$.
The edges from even to odd labels have coefficient $2/\pi^2$. In the odd--odd conditional edge law, at prime $3$ the opposite-divisibility probability is $1/2$ and the probability neither is divisible is $1/2$. Within the latter event the probability of exactly one endpoint avoiding $S$ is $2(A_S-B_S)$; the prime coordinates are independent. The cut's total coefficient is therefore $(5/2+A_S-B_S)/\pi^2$. These leading counts and the error $O(N^2/(\log N\log\log N))$ are uniform by the same CRT and deletion argument used in Theorem~\ref{thm:interval-k4-exact}.

Adding a prime $p\notin S$ changes $A_S-B_S$ by $(2B_S-A_S)/(p+1)$. To maximize over finite sets, if $S$ contains $p$ but omits a smaller prime $q\ge5$, set $T=S\setminus\{p\}$. If $2B_T\ge A_T$, replacing $p$ by $q$ does not decrease the objective; if $2B_T<A_T$, deleting $p$ increases it. Iterating, since either the size or the sum of prime indices decreases, gives an initial segment with objective at least the original one. For initial segments the successive differences have the sign of $2\prod_{p\in S}(1-1/p)-1$. This quantity is positive through the prime $19$ and negative after inclusion of $23$, by direct rational multiplication, and is thereafter decreasing. Thus the maximum is attained at $S=\{5,7,11,13,17,19,23\}$, giving $5/2+A_S-B_S=38623373/13934592$.

For the upper bound use the weighted sampling lemma with $r=4$, small primes $2,3,5,7,11,13,17$, and $20$ slots (the next prime is $19$). Encode the seven small-prime types by bits $1,2,4,8,16,32,64$. Let $\mathcal D$ consist of the $1094$ unordered compatible type pairs, including $(0,0)$, and use the same formula for $W_{st}$ as in Theorem~\ref{thm:interval-k4-exact}, now over these seven primes. We have $\sum W_{st}=3$ and
$\pi^2e(G)/N^2=\sum W_{st}x_{st}+O(1/(\log N\log\log N))$.

The accompanying finite certificate \texttt{k5\_upper\_certificate17.json} gives $288$ weighted clique inequalities. Each row lists the nonempty type codes $t_i$, their positive integer weights $b_i$, the number $d$ of unit-weight empty slots, a positive integer multiplier $m_j$, and the exact weighted four-part Tur\'an maximum $L_j$. Write $a^{(j)}_{st}$ for its weight-product coefficients as before: $a_{00}=\binom d2$, $a_{0,t_i}=db_i$, and $a_{t_i,t_h}=b_ib_h$ for distinct listed types, with all other coefficients zero. The finite identities and inequalities checked by \texttt{verify\_k5\_certificate157.py} are
\[
 d+\#\{t_i\}=20,\qquad t_i\cap t_h=\varnothing\ (i\ne h),
 \qquad
 \sum_j m_ja^{(j)}_{st}\le10^{11}W_{st}\quad((s,t)\in\mathcal D),
\]
\[
 \sum_j m_j\left(\sum_{\mathcal D}a^{(j)}_{st}-L_j\right)=22246002299.
\]
For verification of $L_j$, distribute the row weights among four parts and minimize the sum of squared part weights. An exact dynamic program begins with $(0,0,0,0)$, adds each of the $20$ weights to every possible part of every current sorted four-tuple, and sorts the results, removing duplicates. The minimum squared sum over the final states gives the exact maximum cross weight; all transitions preserve precisely the possible part-weight tuples up to permutation. This and the integer column comparisons are independent of the method used to find the certificate.

In each row the sampling lemma gives $\sum a^{(j)}x\le L_j+O(P_y/N)$, with $y=(\log N)/2$. Thus, since $1-x_{st}\ge0$ and the coefficient comparisons hold,
\[
 \begin{split}
 \sum W_{st}(1-x_{st})
 &\ge10^{-11}\sum_jm_j\sum a^{(j)}_{st}(1-x_{st})\\
 &\ge10^{-11}(22246002299)-O(P_y/N).
 \end{split}
\]
Subtract from $3$, use the uniform host count, and let $N\to\infty$. This gives $\pi^2 f_4\le 277753997701/10^{11}$.
\end{proof}
Numerically these bounds are $0.2808382\ldots\le l_4\le f_4\le0.2814236\ldots$. They leave a gap in the five-clique-free coefficient. Theorem~\ref{thm:exact-four-cut} below gives equality for four-part cuts.

\section{Sequential prime cuts and the five-clique-free problem}\label{nav:sec:five-clique-extremum}

A natural class of arithmetic cuts considerably larger than that used in Theorem~\ref{thm:interval-k5-bracket} is obtained from ordered, pairwise disjoint finite prime sets $S_1,\ldots,S_{r-1}$. Assign a label to the first $S_j$ containing one of its prime divisors, and assign labels not so allocated to the last part. Empty sets and unused primes are allowed. We call these \emph{sequential prime cuts}. The definition prescribes a cut, not an additional independence requirement on any of its parts.

\begin{theorem}[Finite optimization of sequential prime cuts]\label{thm:sequential-prime-cuts}
For each $r\ge2$ the maximum limiting edge coefficient of sequential prime cuts is attained by finite prime sets whose union is an initial segment of the primes. Put
\[
 A(S)=\prod_{p\in S}\frac p{p+1},\qquad
 B(S)=\prod_{p\in S}\frac{p-1}{p+1},\qquad
 C(S)=1-2A(S)+B(S).
\]
Define $L_r=1$ and recursively $L_j=C(S_j)+B(S_j)L_{j+1}$ for $j=r-1,\ldots,1$. The coefficient is $3(1-L_1)/\pi^2$. An optimal choice can be found by minimizing $L_1$ over partitions of the initial prime segments whose product $\prod_p(1-1/p)$ is at least $4^{-(r-1)}$. The nonempty blocks can be ordered by nondecreasing $C(S_j)/(1-B(S_j))$. There is an optimal choice with $S_1=\{2\}$.
\end{theorem}
\begin{proof}
Under the compatible-pair law of Lemma~\ref{lem:primewise-clique-coupling}, a prime $p$ occurs in either specified endpoint with probability $1/(p+1)$ and in neither with probability $(p-1)/(p+1)$. Coordinates are independent. For a block $S$, both endpoints meet the block with probability $C(S)$, and both avoid it with probability $B(S)$. The probability of a monochromatic pair is therefore exactly $L_1$. For any fixed finite choice, CRT counting and the large-prime deletion estimate in Theorem~\ref{thm:interval-triangle-free-extremum} give the asserted limiting coefficient, uniformly in the interval. The quantity $L_j$ is a probability and is strictly positive because the final part has positive pair mass.

Holding the other blocks fixed, including the subsequent loss $L$, adding a prime $p$ to a block $T$ changes the loss at that block by
\[
 \frac{2}{p+1}\bigl(A(T)-(1+L)B(T)\bigr).
\]
Earlier avoidance probabilities multiply this difference by a positive factor. Thus if deletion of an assigned prime improves the objective, delete it; otherwise replacing it by a smaller unassigned prime cannot increase the loss. Repeatedly doing these operations when possible terminates since the sum of the indices of the assigned primes decreases at each step. At termination the union is an initial segment and no deletion improves the loss. For each nonempty $S_j$, remove any $p\in S_j$ in the displayed comparison; the no-improvement condition gives
\[
 \prod_{q\in S_j\setminus\{p\}}(1-1/q)
 =B(S_j\setminus\{p\})/A(S_j\setminus\{p\})
 \ge\frac1{1+L_{j+1}}\ge\frac12.
\]
Restoring $p$ gives $\prod_{q\in S_j}(1-1/q)\ge1/4$. Multiplying over blocks bounds the union product below by $4^{-(r-1)}$. By Mertens' product theorem there are finitely many such initial segments. Every finite ordered choice is weakly dominated by one in this finite family, proving attainment and the proposed finite optimization.

For adjacent nonempty blocks $S,T$, the loss difference between orders $S,T$ and $T,S$, before multiplying by earlier avoidance probabilities, is
\[
 (1-B(T))C(S)-(1-B(S))C(T).
\]
It is independent of their common suffix. Swapping inversions therefore proves the ordering assertion. In particular singleton blocks, for which $C=0$, may precede the others. A global optimum has no empty block (inserting an unused singleton there strictly reduces its positive suffix loss), and an optimizing initial segment contains $2$. If the block containing $2$ has other primes, deleting one of them cannot increase loss: the remaining block $T$ contains $2$, so $A(T)/B(T)\ge2\ge1+L$. Remove all such primes, preserving optimality, and move the singleton $\{2\}$ to the front by adjacent swaps. This proves the final assertion.
\end{proof}

\begin{theorem}[Exact optimum of all four-part sequential prime cuts]\label{thm:k5-sequential-exact}
The maximum limiting coefficient over all four-part sequential prime cuts is
\[
 \frac{38623373}{13934592\pi^2}.
\]
In particular it is not possible to improve the lower bound in Theorem~\ref{thm:interval-k5-bracket} merely by reallocating primes among ordered finite blocks, enlarging those blocks, or changing their order.
\end{theorem}
\begin{proof}
By Theorem~\ref{thm:sequential-prime-cuts} choose an optimum with first block $\{2\}$ and two remaining nonempty blocks. Prime $3$ can be assumed assigned to one of these blocks. If it is not, replace any prime of either nonempty block by $3$ using the no-improving-deletion condition from global optimality and the marginal formula of that theorem. This does not increase loss and does not affect the first block.

For any finite set of excluded primes, one can choose a finite set $S$ outside it such that $1-2A(S)+2B(S)<1/2$. Indeed take consecutive available primes, stopping just when $P=\prod_{p\in S}(1-1/p)$ first becomes at most $1/2$; this is possible by divergence of the prime reciprocal sum. If $q$ is the last prime, then $(1-1/q)/2<P\le1/2$. Since $A(S)=P/\prod_{p\in S}(1-p^{-2})$,
\[
 A(S)-B(S)=\frac{P(1-P)}{\prod_{p\in S}(1-p^{-2})}
 >\frac{(1-q^{-2})/4}{1-q^{-2}}=\frac14.
\]
Consequently, if the block containing $3$ is the second block, the optimal suffix loss is less than $1/2$ (replace the third block by such an available set otherwise). Any other prime in the second block can be deleted to decrease the loss, since the remaining $T$ contains $3$ and $A(T)/B(T)\ge3/2>1+L$. Thus the second block is the singleton $\{3\}$.

It remains to consider $3$ in the third block. Write the second block as $W$ and the third as $\{3\}\cup V$, with $W,V$ disjoint and all their primes at least five. If $V$ is empty, move the singleton $\{3\}$ forward by the ordering rule. Otherwise global optimality requires that for any $p\in V$, deleting $p$ from the third block does not improve loss. With suffix loss one this gives
\[
 \prod_{q\in V\setminus\{p\}}(1-1/q)\ge3/4,
 \qquad A(V)\ge\prod_{q\in V}(1-1/q)\ge3/5 .
\]
Consider replacing the two blocks by $\{3\},W\cup V$. Let $t=B(W)/A(W)$. The difference of old and new residual losses (after the first block, but before multiplication by its avoidance probability) is
\[
 D=\tfrac12-2A(W)+2B(W)+A(V)(A(W)-\tfrac32 B(W)).
\]
This follows by substituting the recursion, using $A(\{3\})=3/4$, $B(\{3\})=1/2$. If $t\ge2/3$, use $A(V)\le1$ to obtain $D\ge C(W)/2\ge0$. If $t<2/3$, use $A(V)\ge3/5$ and
\[
 A(W)=\frac{t}{\prod_{p\in W}(1-p^{-2})}
 \le\frac{\pi^2}{9}t<\frac{10}{9}t.
\]
Here the full Euler product over $p\ge5$ is $9/\pi^2$. Therefore
\[
 D\ge \tfrac12-\frac{10}{9}t
       \left(\frac75-\frac{11}{10}t\right)
 \ge\tfrac12-\frac{49}{99}>0,
\]
where the last bound maximizes the quadratic over the real line. In either case the replacement does not increase loss. We have obtained an optimum with first two blocks $\{2\},\{3\}$. Its remaining optimal block is exactly the set $\{5,7,11,13,17,19,23\}$, by the exchange argument and product threshold in Theorem~\ref{thm:interval-k5-bracket}. Substitution gives the stated coefficient.
\end{proof}

\begin{lemma}[Classical multipartite extremum and an excess-square bound]\label{lem:arithmetic-heavy-classes}
Let $J$ be a complete multipartite graph on $n$ vertices, with independent classes of sizes $n_1,\ldots,n_h$ (including singleton classes if necessary). By the classical multipartite Tur\'an theorem of Bollob\'as, Erd\H{o}s and Straus~\cite[Theorem~2]{BollobasErdosStraus1974}, a maximum $K_{r+1}$-free subgraph of $J$ can be obtained by grouping the original classes into at most $r$ parts and retaining all edges between different parts. In particular, writing $w_i=n_i/n$, every $K_{r+1}$-free subgraph has at most
\[
 \frac{n^2}{2}\left(1-\frac1r-\sum_{i=1}^h(w_i-1/r)_+^2\right)
\]
edges, where $x_+=\max(x,0)$.
\end{lemma}
\begin{proof}
For completeness we give the weighted symmetrization argument for the classical assertion. First clone a vertex of maximum degree within each original independent class onto the entire class, as in Lemma~\ref{lem:interval-finite-turan}. This preserves clique-freeness and earlier twin classes and does not decrease the edge count. The quotient is now an arbitrary $K_{r+1}$-free graph on the original classes, with vertex weights $n_i$ and edge weights $n_i n_j$. Among maximizing quotients choose one with the fewest independent twin classes. If two twin classes are nonadjacent, clone the neighborhood of a representative of one onto all vertices of the other, preserving their individual vertex weights. The change in weighted edge count is the total weight of the replaced class times the difference of weighted degrees of the representatives. Both directions are allowed since the quotient host is complete. Unequal degrees contradict maximality; equal degrees allow a merger without splitting any other twin class. The resulting quotient is complete multipartite, with at most $r$ parts.

If its normalized part masses are $a_1,\ldots,a_r$, padded with zeros, the edge count is $n^2(1-\sum_j a_j^2)/2$. For any part containing one or more weights exceeding $1/r$, its positive excess over $1/r$ is at least the sum of the positive excesses of those weights. Squaring and summing gives
\[
 \sum_{j=1}^r a_j^2-\frac1r
 =\sum_{j=1}^r(a_j-1/r)^2
 \ge\sum_i(w_i-1/r)_+^2.
\]
This proves the bound, even if several large classes share a part.
\end{proof}

\begin{theorem}[Vanishing second-order term in the arithmetic Tur\'an law]\label{cor:sequential-cut-large-r}
Let $g_r$ be the maximum limiting coefficient of the sequential prime cuts in Theorem~\ref{thm:sequential-prime-cuts}. Put
\[
 A_r=\frac{e^{-2\gamma}}{2r(\log r)^2}.
\]
As $r\to\infty$, all three deficits satisfy
\[
 \frac3{\pi^2}-f_r=A_r+o(A_r/\log r),\qquad
 \frac3{\pi^2}-l_r=A_r+o(A_r/\log r),\qquad
 \frac3{\pi^2}-g_r=A_r+o(A_r/\log r).
\]
Thus the coefficient of $1/(r(\log r)^3)$ vanishes, even within the deterministic sequential prime family. Moreover, for $r=r_N\to\infty$ with $r(\log r)^2=o(\log N)$, uniformly over all intervals $I$ of order $N$,
\[
 \begin{split}
 e(H_I)-\operatorname{ex}(H_I,K_{r+1})&=N^2 A_r+o(N^2 A_r/\log r),\\
 e(H_I)-M_r(H_I)&=N^2 A_r+o(N^2 A_r/\log r).
 \end{split}
\]
\end{theorem}
\begin{proof}
Write $L=\log r$, $v(x)=\prod_{p\le x}(1-p^{-1})$, and $J(x)=\prod_{p>x}(1-p^{-2})$. We use
\[
 v(x)=\frac{e^{-\gamma}}{\log x}(1+O((\log x)^{-2})),
 \qquad
 1-J(x)\sim\frac1{x\log x}.
\]
The strengthened first estimate follows by partial summation of the classical prime number theorem with remainder $\vartheta(x)=x+O(x/(\log x)^2)$ (for example, see~\cite{FioriKadiriSwidinsky2023}): integrating against $1/(t\log t)$ gives $\sum_{p\le x}p^{-1}=\log\log x+B+O((\log x)^{-2})$. The terms of degree at least two in $-\log(1-p^{-1})$ have tail $O(1/x)$; Mertens' product theorem identifies the resulting constant as $\gamma$. The second estimate follows by partial summation of the prime number theorem and expansion of the convergent product.

\emph{Lower bounds on the loss.}
Fix $0<a<1$. Let $R$ consist of the labels avoiding every prime at most $ar$. For each prime $ar<p\le r$, keep the independent class of labels in $R$ whose least prime divisor is $p$. Its relative density within $R$ is
\[
 w_p=\frac1p\prod_{ar<q<p}(1-1/q).
\]
Replace the host on $R$ by the complete multipartite superhost with these classes and singleton vertices for the remainder. Every arbitrary $K_{r+1}$-free subgraph of $H_I[R]$ is also a subgraph of this superhost. As $N\to\infty$ for fixed $r$, Lemma~\ref{lem:arithmetic-heavy-classes}, CRT counting and the large-prime deletion estimate show that its necessary loss from the whole host, divided by $N^2$, is at least
\begin{equation}\label{eq:second-turan-heavy-lower}
 \frac{v(ar)^2}{2}\left(\frac1r+
         \sum_{ar<p\le r}(w_p-1/r)_+^2-(1-J(ar))\right)-o_N(1).
\end{equation}
Indeed the original host on $R$ has leading coefficient $v(ar)^2J(ar)/2$, whereas the superhost extremum is at most $v(ar)^2(1-1/r-\sum(w_p-1/r)_+^2)/2$. All omissions outside $R$ are nonnegative.

For fixed $a$, uniformly over the indicated primes $p$, one has $p w_p=1+O_a(1/L)$ by the prime number theorem. The prime number theorem also implies that the measures $(L/r)\sum_{ar<p\le r}\delta_{p/r}$ converge on $[a,1]$ to Lebesgue measure, where $\delta_t$ denotes a unit point mass. Thus
\[
 rL\sum_{ar<p\le r}(w_p-1/r)_+^2
 \longrightarrow \int_a^1(1/t-1)^2\,dt
 =1/a-a+2\log a.
\]
Here the integrands converge uniformly, including at $t=1$. Substituting $1-J(ar)=(1/a+o_a(1))/(rL)$ and
$v(ar)^2=e^{-2\gamma}L^{-2}(1-2\log a/L+O_a(L^{-2}))$ into~\eqref{eq:second-turan-heavy-lower}, and first taking $N\to\infty$, gives
\[
 \frac3{\pi^2}-f_r\ge A_r(1-a/L+o_a(1/L)).
\]
The normalized second-order lower limit is at least $-a$ for every fixed $a>0$, hence at least zero. This use of the independent classes is essential: the unweighted Tur\'an bound on $R$ alone omits the sum of excess squares.

\emph{Upper bounds on the loss by sequential cuts.}
Fix $b>1$. Use one singleton prime block for each prime at most $r$; let $s=\pi(r)$, $k=r-s$. The remaining labels have density $v(r)$, and we describe $k$ residual parts by their relative ordinary (not coprime-pair) densities. List the $m=\pi(br)-\pi(r)$ primes $p$ in $(r,br]$. For large $r$, $m<k-1$. Use one such prime in each of the first $m$ residual blocks, in increasing order, and no such prime in the other blocks. Fill each of the first $k-1$ residual blocks, after its prescribed prime if any, by unused primes exceeding $r^3$, stopping upon reaching relative mass $1/k$. If the prescribed prime already attains that mass no filler is needed. In fact the mass contributed by a prescribed prime is at most $1/p<1/r<1/k$. At each step the available ordinary mass is the proportion avoiding all previous blocks, by independence of prime coordinates. The addition of a filler prime changes the relative block mass by at most $r^{-3}$. Divergence of the sum of reciprocal primes ensures that the threshold is reached after finitely many additions: the available total mass exceeds $1/k$ even at step $k-1$, because accumulated overshoot is $O(r^{-2})$. The last part consists of all remaining labels.

Denote the residual part masses by $a_j$. Then $a_j=1/k+O(r^{-3})$ for $j<k$, and $a_k=1/k+O(r^{-2})$. In particular $\sum_j a_j^2=1/k+O(r^{-4})$. For a prescribed prime $p$, the subset divisible by $p$ and avoiding all earlier residual blocks is contained in its assigned part, is independent in the coprimality host, and has relative density
\[
 u_p=\frac{1}{p}(1-O_b(1/L)).
\]
Indeed only $m=O_b(r/L)$ parts can precede its block. These independent subsets lie in distinct parts. They save at least their squared masses from the count of potential lost pairs. The original $s$ singleton parts lose no host edges at all. Consequently the total loss coefficient of this finite sequential construction is at most
\[
 \frac{v(r)^2}{2}\left(\frac1k+O(r^{-4})-\sum_{r<p\le br}u_p^2\right).
\]
The prime number theorem yields
\[
 \frac1k=\frac1r\left(1+\frac1L+o(1/L)\right),
 \qquad
 \sum_{r<p\le br}u_p^2=\frac{1-1/b+o_b(1)}{rL}.
\]
Together with the strengthened Mertens estimate, this bounds $3/\pi^2-g_r$ above by $A_r(1+1/(bL)+o_b(1/L))$. The second-order upper limit is at most $1/b$ for every fixed $b>1$, hence at most zero. Since $g_r\le l_r\le f_r$, the two limits prove all three expansions.

\emph{Uniform interval version.}
Keep $a,b$ fixed. In the simultaneous regime, $br\le Y=(\log N)/2$ eventually. Write $P=\prod_{p\le Y}p=N^{1/2+o(1)}$. Complete-period counting gives each of the rough-set and least-prime class sizes used above with relative error $O(P/N)$. The rough-set host edge estimate holds with absolute error
\[
 E_N=O\left(PN+\frac{N^2}{\log N\log\log N}+N\log\log N\right),
\]
by the proof of Theorem~\ref{thm:interval-triangle-free-extremum}, replacing the truncated Euler product by its limit. In the heavy-class lower bound, changing the normalized class masses by total $O(P/N)$ changes the sum of squared positive excesses by $O(P/N)$, since $x\mapsto(x-1/r)_+^2$ is uniformly Lipschitz on $[0,1]$. Thus~\eqref{eq:second-turan-heavy-lower} holds with error $O(E_N/N^2)$, uniformly in the start.

For the matching upper bound in intervals, no very large filler primes are needed. Use the singleton parts for primes at most $r$ and assign each successive least-prime class for $r<p\le br$ to its own residual part. These occupy fewer than $k$ parts and their sizes are at most $|R|/k$ for large $N$: their relative masses are at most $(1+O(P/N))/p$, and $1/k-1/r\asymp1/(rL)$. Here $R$ now denotes the labels avoiding primes at most $r$. Allocate the remaining vertices freely to make all $k$ residual part sizes differ by at most one. Their total possible internal pair count, minus the internal pairs of the assigned independent classes, gives the same upper estimate as above with an additional error $O(PN+N+r)$, since the normalized independent masses are $(1+O_b(1/L)+O(P/N))/p$. Finally $E_N=o(N^2 A_r/L)$ follows from $rL^2=o(\log N)$ and $L\le\log\log N$ eventually. The normalized lower and upper limits are again bounded by $-a$ and $1/b$, with estimates uniform in $I$. Sending $a$ to zero and $b$ to infinity finishes the proof.
\end{proof}

The second-order cancellation is between the cost of dedicating colors to relatively large prime classes and the savings from independent pairs within the remaining classes. The result does not assert exact equality of $f_r,l_r,g_r$ for any additional finite $r$.

\begin{theorem}[A uniform local gap for the residual bipartition]\label{thm:k5-residual-local-gap}
Let $S=\{5,7,11,13,17,19,23\}$ and fix the first two parts to be the evens and the odd multiples of three. On the residual labels, the bipartition according as a label meets $S$ or avoids it has a strict local maximum of the limiting cut coefficient, uniformly over all additional divisibility coordinates. More precisely, consider any finite initial prime cutoff $y\ge23$ and the compatible-pair probability law on primes $5\le p\le y$. Allow an arbitrary change of the two residual colors on a set of marginal probability $a$. There are absolute $c,a_0>0$ such that if $a\le a_0$, the original probability of a cut edge exceeds the modified probability by at least $ca$. The same assertion holds allowing arbitrary measurable subdivisions of each divisibility type, with independent auxiliary coordinates for the two vertices.
\end{theorem}
\begin{proof}
Write $P=\prod_{p\in S}(1-1/p)$ and $P'=P/(1-1/23)$. Direct rational multiplication gives $P<1/2<P'$. Under the compatible-pair law, conditional on one endpoint, the other contains an unoccupied prime $p$ with probability $1/p$, independently, and contains no prime of the first endpoint. At a vertex avoiding $S$, its conditional same-color probability is $P$. At a vertex meeting $S$, that probability is $1-\prod_{p\in S\setminus T}(1-1/p)$, where $T$ is its occupied subset of $S$. The last product is at least $P'$, because deleting any one factor increases $P$ by at least the factor from deleting 23. Thus at every vertex the opposite-color probability exceeds the same-color probability by at least
\[
 \delta=\min(1-2P,2P'-1)>0 .
\]

Let $\nu$ be the marginal product law, with $\Pr(p\text{ occupied})=1/(p+1)$. Relative to $\nu\times\nu$, the pair law in coordinate $p$ has density $1-p^{-2}$ on $(0,0)$, $1+1/p$ on $(0,1),(1,0)$, and zero on $(1,1)$. Its fourth moment is at most $1+C_0/p^2$ for an absolute $C_0$, as follows by substituting the two marginal probabilities (or expanding the two factors). Hence the full joint density has bounded $L^4(\nu\times\nu)$ norm, by convergence of $\sum_p p^{-2}$, with absolute bound $C_1$ independent of $y$. Auxiliary independent coordinates do not change this norm or the conditional gap. For any set $A$ with $\nu(A)=a$, H\"older's inequality gives $\Pr(X,Y\in A)\le C_1 a^{3/2}$.

Let $b(X,Y)$ be the original indicator of a cross-color pair. Flipping color precisely on $A$ changes $b$ only when exactly one endpoint is in $A$. By symmetry the difference of new and old expected values is
\[
 2\mathbb E[\mathbf1_A(X)(1-2b(X,Y))]
 -2\mathbb E[\mathbf1_A(X)\mathbf1_A(Y)(1-2b(X,Y))]
 \le -2\delta a+2C_1a^{3/2}.
\]
Take $a_0\le(\delta/(2C_1))^2$ and $c=\delta$. This proves the claim. In particular additional, arbitrarily large primes cannot improve the cut by a sufficiently small change of its residual colors. This is a local result, not a global assertion about all cuts or all $K_5$-free subgraphs.
\end{proof}

For intervals the local estimate has edge error $O(N^2/(\log N\log\log N))$. To see this, take $y=(\log N)/2$ and, conditional on the truncated compatible-pair types, choose vertices uniformly in their respective residual type classes. Arbitrary subdivisions of those classes correspond to the auxiliary coordinates of the theorem. CRT counts give the same relative $1+O(P_y/N)$ factor for the ordered pair probability of each compatible distinct pair, as in Lemma~\ref{lem:weighted-clique-sampling}. The large-prime deletion estimate supplies the remaining error. The assertion therefore tests changes even within the divisibility types, not only changes in a fixed finite prime partition.

\subsection{An exact residual extremum and the two initial prime classes}

The first two classes used in the four-part cut can be separated from the problem of optimizing its residual graph. In fact the residual graph admits an exact triangle-free extremal theorem, without any assumption that it is bipartite.

\begin{lemma}[Dominant universal mass in a weighted triangle-free problem]\label{lem:dominant-universal-mass}
Let $B$ be a finite host with positive vertex weights, and add $d\ge2$ universal slots, each of weight $u/d$ with $u>0$. Give each permitted edge its weight product, except that edges between two universal slots may have their products multiplied by any fixed $\beta>0$. Suppose that for every vertex $v$ of $B$ the total weight of its neighbors in $B$ is strictly less than $u$. Then the maximum weight of a triangle-free subgraph of this host equals the maximum weight of a bipartite subgraph.
\end{lemma}
\begin{proof}
As in the empty-slot symmetrization of Theorem~\ref{thm:color-coupled-turan}, choose a maximum-weight triangle-free subgraph with the fewest twin classes of universal slots. The two possible cloning operations on any two nonadjacent distinct classes are allowed, since the universal slots have equal weights and a constant edge weight on their mutual pairs. The weighted-degree comparison either improves the maximum or merges the classes. Therefore the distinct universal classes are completely joined, and there are one or two of them.

If there is one universal class, every vertex not joined to it can be joined to the entire class after deleting all its edges to already joined vertices of $B$. The new graph is triangle-free: the only new triangles would use the universal class and a vertex already joined to it. The edge gain is the vertex weight times $u$, and its loss is strictly smaller. Hence all vertices are joined to the universal class in a maximum. No edges within $B$ then remain.

If there are two adjacent classes of weights $x$ and $y$ with $x+y=u$, each vertex of $B$ is adjacent to at most one of them, and adjacency is to the whole class by the twin property. If a vertex is joined to neither, let $a,b$ be the sums of weights of its current neighbors joined to the first and second class, respectively. These two sets are disjoint, and $a+b<u=x+y$. Thus either $a<x$ or $b<y$. Attach the vertex to the corresponding universal class and delete its edges to neighbors already attached to that class. This preserves triangle-freeness, and strictly increases weight. In a maximum every vertex is consequently attached to exactly one universal class. Vertices attached to the same class are independent; placing vertices attached to the first class with the second class, and conversely, gives a proper two-coloring. All edge-weight comparisons use only the ordinary products for edges incident to $B$, so the argument holds for every stated $\beta$.
\end{proof}

\begin{theorem}[Exact triangle-free extremum on labels prime to six]\label{thm:residual-turan-exact}
Let $I$ be any interval of $N$ consecutive positive integers, and let $R=\{a\in I:\gcd(a,6)=1\}$. Put
\[
 S=\{5,7,11,13,17,19,23\},\qquad
 A_S=\prod_{p\in S}\frac p{p+1},\qquad
 B_S=\prod_{p\in S}\frac{p-1}{p+1}.
\]
Uniformly in the starting integer of $I$, both the maximum cut and the maximum triangle-free spanning subgraph of $H_I[R]$ have
\[
 \frac{A_S-B_S}{\pi^2}N^2
 +O\!\left(\frac{N^2}{\log N\log\log N}\right)
\]
edges. The cut separating labels meeting $S$ from labels avoiding $S$ attains this asymptotic value.
\end{theorem}
\begin{proof}
Use the seven types of prime coordinates indexed by $S$ (there are $2^7$ divisibility types). In the conditional ordinary divisibility law on integers prime to six, let $w_s$ be the mass of type $s\subseteq S$ and let $u=w_\varnothing$. Put
\[
 J_S=\prod_{p\in S}(1-p^{-2}),\qquad
 u=\frac{331776}{676039}.
\]
The mass of all types disjoint from $s$ is $D_s=\prod_{p\in s}(1-1/p)$. For every nonempty $s$,
\[
 D_s\le22/23<2u.
\]
In particular, the compatible-neighbor mass among the nonempty types is $D_s-u<u$.

Apply the color coupling of Theorem~\ref{thm:color-coupled-turan} to this residual collection of primes, using the next prime $29$. There are $d=29+1-7=23$ empty slots, each of weight $u/d$, and one slot of weight $w_s$ for each nonempty $s$. The seven least-prime colors and the $d$ separate empty-slot colors make $30$ colors. For each prime $p>23$ up to $Y=(\log N)/2$, assign that prime to one of these colors with probability $1/(p+1)$ for each color, or to none otherwise. Select labels uniformly within their stipulated full classes in $R$. For permissible sample pairs use ordinary weight products except for empty--empty pairs, which have their products multiplied by $\beta=d/(d-1)$. Thus the sum of permissible weight products on empty--empty pairs, after this correction, is $u^2/2$.

Any sampled subgraph of a triangle-free graph in $H_I[R]$ is triangle-free. Lemma~\ref{lem:dominant-universal-mass} shows that the maximum sample weight is attained by a bipartite subgraph, so it is enough to evaluate a finite maximum cut. We show that its value is exactly $u(1-u)$.

Take a cut in the sample, keeping all permitted edges between its two sides. By symmetry let $z\in\{0,1,\ldots,11\}$ be the number of empty slots on the side with fewer empty slots. Their total weight is $x=zu/d$, while the other empty slots have total weight $u-x$. Let $F$ be the set of nonempty types on the side with more empty slots. Relative to the cut having all empty slots on one side and all nonempty types on the other, the gain in edge weight is
\begin{equation}\label{eq:residual-cut-gain}
 -x(1-u)+\beta x(u-x)
 +\sum_{s\in F}w_s(D_s-2u+2x)
 -2\!\sum_{\substack{s<t\in F\,;\ s\cap t=\varnothing}}w_sw_t .
\end{equation}
Indeed the loss on mixed empty--nonempty pairs is $x(1-u)+(u-2x)\sum_{s\in F}w_s$, while the new edges between nonempty types have weight $\sum_{s\in F}w_s(D_s-u)$ minus twice the compatible pair weight internal to $F$. This gives the displayed expression after adding the tilted empty--empty weight.

Here is an exact finite evaluation of \eqref{eq:residual-cut-gain}. It involves only integer additions and comparisons. Encode the seven primes by bits in increasing order, let $M=\prod_{p\in S}p=37182145$, and set $W_s=Mw_s$, $E_s=MD_s$, $U=Mu=18247680$, and $V=M-U$. After multiplication by $M^2d(d-1)$ the expression is
\[
 C_z+\sum_{s\in F}b_s
 -\!\sum_{\substack{s<t\in F\,;\ s\cap t=\varnothing}}2d(d-1)W_sW_t,
 \quad
 \begin{cases}
 C_z=-zUV(d-1)+z(d-z)U^2,\\
 b_s=\bigl(d(E_s-2U)+2zU\bigr)W_s(d-1).
 \end{cases}
\]
The integers $W_s$ are products of $p-1$ for the unoccupied coordinates, and $E_s$ are products of $p-1$ for the occupied coordinates and $p$ for the unoccupied coordinates.

For completeness, the following recursion certifies an upper bound on the integer expression. Start with constant $C_z$ and scores $b_s$ for all nonempty types. Discard nonpositive scores, since their inclusion cannot improve any extension (all remaining pair penalties are nonnegative). If the current constant plus the sum of positive scores is at most the target, terminate this branch. Otherwise branch on the type with the largest positive score, breaking ties by the smallest bit code. In the exclusion branch simply discard its score; in the inclusion branch add that score to the current constant, discard its score, and subtract $2d(d-1)W_sW_t$ from the score of each remaining compatible type $t$. These operations account exactly for all terms with the selected type and leave the residual pair penalties unchanged. In particular every termination certifies an upper bound for all extensions of the current choices. With the indicated targets, the numbers of visited nodes, counting the root and the terminating nodes, are
\[
 \begin{array}{c|rrrrrrrrrrrr}
 z&0&1&2&3&4&5&6&7&8&9&10&11\\\hline
 \text{target}&0&0&-1&-1&-1&-1&-1&-1&-1&-1&-1&-1\\
 \text{nodes}&1&3&9&11&21&25&37&41&53&65&79&97
 \end{array}
\]
The small integer recursion is independently reproducible by
\texttt{verify\_residual\_turan.py}; it has $442$ nodes in total. For $z=0,F=\varnothing$ the gain is zero. There is also equality at $z=1,F=\{\{23\}\}$, by the same integer formula. Thus the finite maximum cut, and hence the maximum triangle-free sample weight, is exactly $u(1-u)$.

To pass to intervals, for a fixed permissible pair of slots the joint tail-type law is the independent divisibility law conditioned on compatibility, and the relative count of each full type is $1+O(P_Y/N)$, where $P_Y=\prod_{p\le Y}p$. Thus, as in the proof of Theorem~\ref{thm:color-coupled-turan}, if the expected weight of the sample from a spanning subgraph $G$ of $H_I[R]$ is $T$, then
\begin{equation}\label{eq:residual-sample-transfer}
 \frac{e(G)}{N^2}=\frac{1}{9}\prod_{23<p\le Y}(1-p^{-2})T+O(P_Y/N).
\end{equation}
Here $1/9$ accounts for the two labels each having density $1/3$ of being prime to six. For example, for distinct compatible small types, the expected sample-edge indicator equals the corresponding proportion of compatible truncated pairs up to $O(P_Y/N)$; multiplying its slot weight by the displayed factor gives the full pair contribution. For equal empty types the correction $\beta$ gives exactly the requisite half pair mass, with the coincident-label error $O(1/N)$. This proves the identity also for that type.

For triangle-free $G$ we have $T\le u(1-u)$. Since $\prod_{p\ge5}(1-p^{-2})=9/\pi^2$ and $u/J_S=A_S$, $u^2/J_S=B_S$, the limiting upper coefficient is $(A_S-B_S)/\pi^2$. The tail-product error is $O(1/(\log N\log\log N))$ and $P_Y/N=N^{-1/2+o(1)}$. The same counts for the prescribed cut, subtracting the large-prime conflicts as in Theorem~\ref{thm:interval-triangle-free-extremum}, give its matching lower bound. All estimates are uniform in the initial integer.
\end{proof}

\begin{corollary}[An exact five-clique-free coefficient with saturated initial prime cuts]\label{cor:k5-saturated-prime-cuts}
Write $I=E\sqcup D\sqcup R$, where $E$ is the set of even labels, $D$ the set of odd multiples of three, and $R$ the labels prime to six. Let $G\subseteq H_I$ be spanning and $K_5$-free, and let $m$ count the edges of $H_I$ absent from $G$ that run between these three classes. With absolute implied constants,
\[
 e(G)\le \frac{38623373}{13934592\pi^2}N^2
       +O\!\left(m+\frac{N^2}{\log N\log\log N}\right).
\]
In particular the four-part cut of Theorem~\ref{thm:interval-k5-bracket} is asymptotically optimal among all $K_5$-free subgraphs for which $m=o(N^2)$. The exact same coefficient holds for the maximum over all four-part cuts having $E$ and $D$ as two entire parts, with the remaining two parts partitioning $R$ arbitrarily.
\end{corollary}
\begin{proof}
The unrestricted graph $G[R]$ is not assumed triangle-free. Use the fixed residual sample of Theorem~\ref{thm:residual-turan-exact}, with $127+23$ slots. We claim that the probability it contains a triangle is $O(m/N^2+1/(\log N\log\log N))$.

For each fixed triple of mutually permissible residual slots, its small types are pairwise disjoint, and its three coupling colors are distinct. At any tail prime $23<p\le Y$ the joint distribution of their occupancies puts that prime in one specified slot with probability $1/(p+1)$ for each slot, and in none with probability $(p-2)/(p+1)$. Extend this triple by two auxiliary slots having small types exactly $\{2\}$ and $\{3\}$ on the primes up to $23$. Conditional on the tail occupancy of the triple, give the prime to neither auxiliary slot when it occurs in the triple. When it occurs in none of the triple slots, give it to either one specified auxiliary slot with conditional probability $1/(p-2)$ for each, and give it to neither otherwise. Make the choices independently across tail primes, and draw a label uniformly from each auxiliary slot's resulting full type. The joint tail law on the five slots is now the five-slot clique coupling: a specified slot receives the prime with probability $1/(p+1)$. The conditional construction leaves the original triple and its labels unchanged. In particular every pair involving an auxiliary slot has the compatible-pair law with its stipulated small types, just as in Theorem~\ref{thm:color-coupled-turan}.

There are seven such auxiliary pairs. Each runs between different classes of $E,D,R$. By the full type count, the probability of any prescribed ordered truncated-compatible vertex pair in such a slot pair is $O(N^{-2})$, with an absolute constant since the small types are fixed and have positive masses. The total number of truncated pairs interclass that are not edges of $G$ is at most $m+O(N^2/(\log N\log\log N))$: the additional pairs are precisely the possible large-prime conflicts. A union bound therefore gives probability $O(m/N^2+1/(\log N\log\log N))$ that any of the seven auxiliary edges fails to belong to $G$. If the original triple is a triangle of $G$, at least one auxiliary edge must fail, since otherwise the five slots would form a $K_5$ in $G$ (and all five labels would be distinct, as any graph clique requires). This bounds the probability of a triangle on that triple. Triples that are not mutually permissible cannot form a triangle; summing over the fixed finite number of other triples proves the claim.

On the event that the residual sample is triangle-free, its weight is at most $u(1-u)$ by the proof of Theorem~\ref{thm:residual-turan-exact}; on the complementary event its weight is bounded by an absolute constant (the total allowed sample weight is at most $1/2$). Inserting this expected weight bound into \eqref{eq:residual-sample-transfer} proves
\[
 e(G[R])\le\frac{A_S-B_S}{\pi^2}N^2
 +O\!\left(m+\frac{N^2}{\log N\log\log N}\right).
\]
The host has no edges within $E$ or within $D$, and its total edge count between the three classes is $(5/(2\pi^2))N^2+O(N^2/(\log N\log\log N))$, by the primewise counts of Theorem~\ref{thm:interval-k5-bracket}. Adding the two bounds gives the result. The lower construction retains all permitted interclass edges, so $m=0$. In the cut problem with two prescribed parts the residual graph is already bipartite, and the exact limit follows directly from Theorem~\ref{thm:residual-turan-exact}.
\end{proof}

Consequently, if the unrestricted coefficient $f_4$ exceeds the candidate value, any sequence approaching $f_4$ must omit a positive limiting proportion of all pairs of vertices (in host edges running between the first two prime classes and the residual class). In contrast, changing the residual two parts arbitrarily, or replacing their bipartite graph by a triangle-free graph, cannot yield a better coefficient while the initial cuts remain asymptotically saturated. The unrestricted question therefore requires a simultaneous modification of the initial prime classes and the residual graph.

\subsection{Local saturation of the full four-part cut}

We strengthen the preceding conditional result by proving a local saturation theorem for arbitrary $K_5$-free subgraphs. The argument permits edits that do not arise from recoloring vertices. Its principal ingredient is a fractional transversal of the four canonical classes inside the compatible neighborhood of a vertex.

Use a finite initial segment of primes $\mathcal P$ containing all primes through $23$, and let $\mu$ be the ordinary product law on its divisibility types: the prime $p$ is occupied independently with probability $1/p$. Within each type we allow an auxiliary finite probability space (in particular, a uniformly chosen label of that type). Two points are compatible if their occupied types are disjoint. The canonical four classes, denoted by $E,D,C,F$, are defined by the primes $2,3$ and $S=\{5,7,11,13,17,19,23\}$: $E$ consists of even types, $D$ of odd types containing $3$, $C$ of types prime to six meeting $S$, and $F$ of types avoiding $2,3$ and $S$. Write $W(x,z)$ for the compatibility indicator and $K(x,z)$ for the indicator that the two points are compatible and have different canonical classes. For a point $x$, set
\[
 v(x)=\int W(x,z)\,d\mu(z)=\prod_{p\in x}(1-1/p),
\]
where $p\in x$ means that the prime is occupied in its type. Conditional on compatibility with $x$, the other point occupies each unoccupied prime independently with probability $1/p$, and occupies none of the primes in $x$.

\begin{lemma}[A strict fractional transversal of the canonical classes]\label{lem:k5-fractional-transversal}
Suppose $x\in C\cup F$, put $Q=S\setminus x$ and $P=\prod_{p\in Q}(1-1/p)$, and let
\[
 a(x)=\tfrac13\min(P,1-P).
\]
The compatible mass in the canonical class of $x$ is $a(x)v(x)$. There is an absolute $\eta>0$ with the following property whenever $a(x)>0$. One can jointly sample four points, one in each of $E,D,C,F$, all compatible with $x$ and with each other. For any measurable set $B$ in the class of a slot, its marginal probability is at most
\[
 \frac{\mu(B\cap\{z:W(x,z)=1\})}{a(x)v(x)}
 \begin{cases}
 1,&\text{the canonical class of }x,\\
 1-\eta,&\text{any of the other three classes}.
 \end{cases}
\]
The constant is independent of $\mathcal P$, the auxiliary spaces, and $x$.
\end{lemma}
\begin{proof}
Put $u=\prod_{p\in S}(1-1/p)=331776/676039$. One has
\[
 \frac{11}{23}<u<\frac12,
 \qquad u/(1-1/23)>24/47>1/2.
\]
If $x\in F$ then $Q=S$, so $P=u<1/2$. If $x\in C$ then $Q$ is a proper subset of $S$ and $P\ge u/(1-1/23)>1/2$. These observations give the asserted own-class mass. We work first with the conditional law on the compatible neighbor types at primes at most $23$. On $Q$ write $\nu$ for the independent divisibility law.

We need a fractional matching between nonempty $Q$-types in $C$ of capacities $\nu(s)/3$ and arbitrary $Q$-types in $D$ of capacities $\nu(t)/6$, where pairs must be disjoint. By the max-flow min-cut theorem the maximum matching mass is
\[
 \min_{\mathcal A}\left\{\frac{1-P-\nu(\mathcal A)}3+
                     \frac{\nu(N(\mathcal A))}6\right\},
\]
where $\mathcal A$ ranges over families of nonempty $Q$-types and $N(\mathcal A)$ denotes their disjointness neighborhood. Indeed, add source arcs of the left capacities, sink arcs of the right capacities, and disjointness arcs of capacity larger than the total mass. Every finite minimizing cut contains all right neighbors of its retained left vertices, giving the displayed formula.

For a nonempty family $\mathcal A$, let $J=\{p\in Q:\{p\}\in\mathcal A\}$. Write $b=1-\nu(N(\mathcal A))$. The elementary bounds
\[
 \nu(\mathcal A)\le1-P-P\sum_{p\in Q\setminus J}\frac1{p-1},
 \qquad
 b\le
 \begin{cases}
 1-P,&J=\varnothing,\\
 \prod_{p\in J}1/p,&J\ne\varnothing
 \end{cases}
\]
follow respectively by subtracting the absent singleton masses, and by noting that a type outside the neighborhood intersects every member of $\mathcal A$. Such a type is nonempty and must contain all primes in $J$.

We claim that these bounds imply
\begin{equation}\label{eq:k5-hall-slack}
 2\nu(\mathcal A)-\nu(N(\mathcal A))<
   \max(0,2(1-2P)).
\end{equation}
For $J=\varnothing$, the upper bound for the left side is $2-3P-2P\sum_{p\in Q}1/(p-1)$. Since the sum is at least $1-P$, this is at most $(1-2P)(2-P)$, strictly below the right side (the value $P=1/2$ does not occur). For singleton $J$, use the upper bound
\[
 1+\prod_{p\in J}1/p-2P\left(1+\sum_{p\in Q\setminus J}\frac1{p-1}\right).
\]
For fixed $J$ this expression is nondecreasing as $Q$ is enlarged: adjoining a missing prime $p$ replaces $P(1+h)$, with $h$ the existing sum, by $P(1+h-h/p)$. Enlarge $Q$ to $S$. Now the sum includes at least five terms and is at least
$1/10+1/12+1/16+1/18+1/22>1/3$.
Consequently the expression is at most $6/5-8u/3<0$.
For $|J|\ge2$, adjoining any $p\in Q\setminus J$ increases the displayed bound by
\[
 \frac{2P}{p-1}-
 \left(1-\frac1p\right)\prod_{q\in J}\frac1q
 \ge\frac{2u}{22}-\frac1{35}>0 .
\]
Hence it suffices to check $J=Q$, when the bound is $1-2P+\prod_{p\in Q}1/p$. If $Q\ne S$, then $\prod_{p\in Q}1/p\le P/24$ since $|Q|\ge2$, so the bound is at most $1-47P/24<0$. If $Q=S$ it is less than $2(1-2P)$ because $\prod_{p\in S}1/p<1-2u$. This finishes the proof of \eqref{eq:k5-hall-slack}.

If $x\in C$ and $a(x)>0$, the strict inequality with right side zero shows that all the $C$-capacities can be saturated by the matching even after multiplying all the $D$-capacities by $1-\eta$ for some $\eta>0$. Here strictness for the finitely many nonempty families gives a common slack, while the empty family in the min-cut formula is unchanged. Choose $E$ with small type exactly $\{2\}$ and $F$ with empty type. Each has conditional neighbor mass $P/3>a(x)$, so allocating mass $a(x)$ to each also respects capacities reduced by a common positive factor. Together with the matched $C,D$ types, this is a measure of mass $a(x)$ on disjoint quadruples of small types with the asserted strict capacity bounds.

If $x\in F$, the strict inequality \eqref{eq:k5-hall-slack}, and also the empty family in the min-cut formula, show that the matching mass is strictly greater than $a(x)=u/3$. Thus even after a sufficiently small common reduction in the $C,D$ capacities the admissible matching mass is greater than $a(x)$. Allocate mass $a(x)$ to the empty $F$-type. To obtain strict slack also on the $E$-slot, reserve a small positive mass $\epsilon$ on the quadruple of small types
\[
 (\{2,5\},\{3\},\{7\},\varnothing)
 \quad\text{in the order }E,D,C,F .
\]
All four are compatible with $x$ at these primes. Choose $\epsilon$ smaller than half each relevant positive capacity and smaller than the matching slack. Reducing the two matched capacities of $C$-type $\{7\}$ and $D$-type $\{3\}$ by $\epsilon$ lowers the maximum matching mass by at most $2\epsilon$, by the same min-cut formula. The remaining matching can therefore supply mass $a(x)-\epsilon$, with the $E$-type $\{2\}$ on this remaining mass. The original capacities of the two used even types are $a(x)$ and $u/(3\cdot4)$, respectively. Both can be reduced by a common positive factor while accommodating these masses, since the first is used only to mass $a(x)-\epsilon$ and the second to the strictly smaller reserved mass. Decreasing the factor if necessary respects the reductions for $C,D$ as well. There are only finitely many choices of $Q$, so the same $\eta>0$ works in both cases.

Normalize the constructed mass by $a(x)$ to obtain the joint small-type law. For each $p>23$ in $\mathcal P$ not occupied in $x$, give the prime to one specified slot with probability $1/p$ for each of the four slots, and to none with probability $1-4/p$. For primes occupied in $x$, all slots avoid the prime. These choices are independent across primes and independent of the small-type law. They give the exact conditional single-slot tail laws and compatible pairs. The single-slot auxiliary coordinates can now be chosen independently with their original conditional probabilities at the full types. The small-type capacity comparisons become precisely the marginal bounds in the statement, since $v(x)$ is the total compatible mass.
\end{proof}

\begin{theorem}[Local saturation for arbitrary five-clique-free subgraphs]\label{thm:k5-full-local-saturation}
There exist absolute constants $m_0>0$ and $c>0$ with the following property, uniformly over the finite sets of primes and auxiliary spaces above. Let $G$ be a simple $K_5$-free graph on the resulting points, and suppose all its edges are compatible. Write
\[
 m=\int (K(x,z)-G(x,z))_+\,d\mu(x)d\mu(z),\qquad
 g=\int (G(x,z)-K(x,z))_+\,d\mu(x)d\mu(z),
\]
where $G$ also denotes its adjacency indicator and $t_+=\max(t,0)$. If $m\le m_0$, then
\[
 g\le(1-c)m.
\]
In particular the canonical cut is a strict local maximum, in weighted edge density, not just among four-colorable subgraphs but among all $K_5$-free subgraphs. At $m=0$ there are no additional edges of positive mass.
\end{theorem}
\begin{proof}
Write $M(x)=\int(K(x,z)-G(x,z))_+\,d\mu(z)$ and
$A(x)=\int(G(x,z)-K(x,z))_+\,d\mu(z)$, so their integrals are $m,g$. Within $E$ and within $D$ there are no compatible edges, and $A(x)=0$ for $x$ in those classes. If $x\in C$ has $a(x)=0$, the same conclusion holds, since its own class has zero compatible mass.

For any other residual point $x$ use the four-slot sampling of Lemma~\ref{lem:k5-fractional-transversal}. Let $p(x)$ be the probability that some pair of the sampled points is missing from $G$. All six pairs are compatible cross-class pairs. Since adjoining $x$ cannot create a $K_5$, either one of the four edges from $x$ to the sampled points is missing, or such a sampled pair is missing. The marginal bounds on the four disjoint classes therefore give
\begin{equation}\label{eq:k5-source-charge}
 1\le \frac{a(x)v(x)-A(x)+(1-\eta)M(x)}
              {a(x)v(x)}+p(x),
 \quad\text{whence}\quad
 A(x)\le(1-\eta)M(x)+a(x)v(x)p(x).
\end{equation}
Coinciding with $x$, if possible, simply counts as a missing edge, since the graph has no loops. For the exceptional source classes with $A(x)=0$ define the last term to be zero.

We record a uniform moment estimate. For each of the six pairs of sampled slots, the joint law of the source $x$ drawn from $\mu$ and that pair has bounded $L^4$ density relative to $\mu^3$, when restricted to the sources on which this sampling is used. The small primes contribute only a fixed constant: they have finitely many types of strictly positive ordinary mass, independent of the auxiliary spaces. For each larger prime the law is independent across coordinates. If the prime occupies the source it occupies neither sampled slot; otherwise it occurs in each specified slot with probability $1/p$, in neither with probability $1-2/p$, and never in both. Relative to the independent ordinary law, the density on an allowed state with a single occupation is $1+O(1/p)$, on the all-zero state it is $1+O(1/p^2)$, and on the forbidden states it is zero. The singly occupied states have ordinary mass $O(1/p)$, so the fourth moment is $1+O(1/p^2)$ or smaller. The product of these bounds converges by $\sum_p p^{-2}<\infty$. Conditional auxiliary coordinates cancel in the density comparison. H\"older's inequality and a union bound now imply for any source set $B$,
\begin{equation}\label{eq:k5-charge-moment}
 \int_B a(x)v(x)p(x)\,d\mu(x)\ll (\mu(B)m)^{3/4}.
\end{equation}
In fact $a(x)v(x)\le1$, and the event that a specified compatible cross-class pair is missing has $\mu^2$-mass $m$ before conditioning. This argument also proves $g=0$ if $m=0$, by \eqref{eq:k5-source-charge}.

Assume $0<m<1$ and define the exceptional set
\[
 B=\{x:v(x)<m^{1/32}\}\ \cup\
   \{x:M(x)>m^{1/8}\}.
\]
The product law gives $\int v(x)^{-32}\,d\mu(x)\ll1$ uniformly: the factors $(1-1/p)+p^{-1}(1-1/p)^{-32}$ are $1+O(p^{-2})$. Markov's inequality applied to both tests yields
\begin{equation}\label{eq:k5-bad-mass}
 \mu(B)\ll m^{7/8}.
\end{equation}

For sufficiently small $m$, no added edge has both endpoints outside $B$. To see this, fix such an edge $xy$ in the same canonical class. It must lie in $C$ or $F$. Sample three auxiliary points in the other three classes. If $x,y\in C$, give the auxiliary slots small types $\{2\},\{3\},\varnothing$; if $x,y\in F$, give them $\{2\},\{3\},\{5\}$. These types are mutually disjoint and compatible with both sources. At each prime $p>23$ not occupied in either source, assign the prime to one specified slot with probability $1/p$ for each of the three slots, and to none otherwise; for all other primes all slots avoid the prime. Draw auxiliary coordinates with the original conditional law. This produces five mutually compatible points, with all pairs other than the added edge in different canonical classes.

Each auxiliary marginal has density at most $O(1/(v(x)v(y)))$ relative to $\mu$: at larger primes this follows from conditioning on avoidance of the union of the source types, and the fixed small types cost only a constant. Each pair of auxiliary points has $L^4$ density at most $O((v(x)v(y))^{-2})$ relative to $\mu^2$. For forbidden tail primes the pointwise density is bounded by $(1-1/p)^{-2}$, whose product over the union of source types is at most $(v(x)v(y))^{-2}$. For the remaining tail primes the fourth moments are again bounded by $1+O(p^{-2})$, since the probabilities of occupying the prime in a specified slot are $1/p$ and joint occupation is forbidden. The fixed small types contribute an absolute constant. Hence a union bound for the six source--auxiliary pairs and three auxiliary--auxiliary pairs gives probability of a missing edge at most
\[
 O\left((M(x)+M(y))(v(x)v(y))^{-1}
       +m^{3/4}(v(x)v(y))^{-2}\right)
 =O(m^{1/16}+m^{5/8}).
\]
Here every tested pair is in different canonical classes, so the appropriate missing mass is bounded by $M(x),M(y)$ or $m$. For all sufficiently small $m$ the bound is less than one. There is then a realization giving a $K_5$, since the source edge is present and every tested pair is an edge; this contradicts the hypothesis. The argument also applies if the auxiliary spaces contain atoms, because a realization of all the edges cannot repeat a vertex.

All added edges thus meet $B$. Symmetry gives
\[
 g\le2\int_B A(x)\,d\mu(x),
 \qquad
 2\int_B M(x)\,d\mu(x)\le m+\mu(B)^2.
\]
For the second inequality the extra contribution is at most the mass of the missing pairs internal to $B$. Integrate \eqref{eq:k5-source-charge} over $B$, and use \eqref{eq:k5-charge-moment} and \eqref{eq:k5-bad-mass}, to obtain
\[
 g\le (1-\eta)m+O(m^{7/4}+m^{45/32}).
\]
Both error exponents exceed one. After decreasing an absolute $m_0$ this yields the desired inequality with $c=\eta/2$. All constants are independent of the prime cutoff and auxiliary spaces.
\end{proof}

\begin{corollary}[Uniform interval stability in a neighborhood of the canonical cut]\label{cor:k5-local-interval}
Let $C_I^{(4)}$ be the four-part coprimality cut of Theorem~\ref{thm:interval-k5-bracket} on an interval of $N$ consecutive positive integers, and let $G\subseteq H_I$ be a spanning $K_5$-free subgraph. Define
\[
 d_I=|E(C_I^{(4)})\setminus E(G)|.
\]
There exist absolute $\delta,c_*>0$ such that whenever $d_I\le\delta N^2$,
\[
 e(G)\le e(C_I^{(4)})-c_*d_I+
 O\!\left(\frac{N^2}{\log N\log\log N}\right).
\]
Moreover the edit distance to $C_I^{(4)}$ is at most $2d_I+O(N^2/(\log N\log\log N))$ in this regime.
\end{corollary}
\begin{proof}
Take the cutoff $Y=(\log N)/2$ and give the labels the probability law obtained by choosing the ordinary product type up to $Y$, then a uniform label within it. By complete-period counting each label has probability $(1+O(P_Y/N))/N$ uniformly, where $P_Y=\prod_{p\le Y}p=N^{1/2+o(1)}$. The graph $G$ is still $K_5$-free, and all its edges are truncated-compatible. The truncated canonical cut differs from $C_I^{(4)}$ by at most $L=O(N^2/(\log N\log\log N))$ large-prime conflicts. The model's ordered missing mass is $2d_I/N^2+O(L/N^2+P_Y/N)$ and its ordered added mass is $2|E(G)\setminus E(C_I^{(4)})|/N^2+O(P_Y/N)$ (all true edges are truncated-compatible). For $\delta$ sufficiently small the missing mass is within the range of Theorem~\ref{thm:k5-full-local-saturation} for all large $N$. Its inequality gives both conclusions, with the asymptotic errors uniform in the interval.
\end{proof}

Thus no arbitrarily small positive-density deformation of the canonical cut can increase its asymptotic edge coefficient, even if the modified subgraph is not four-colorable. A larger asymptotic coefficient, should it exist, requires omission of a fixed positive density of the canonical cross edges. This is a local saturation theorem for the full cut; it does not force an unrestricted extremizer into that neighborhood.

\subsection{Global residual rigidity and localization from the initial prime cuts}

The equality case in the finite residual problem has a second, spurious optimizer. It is important to exclude it using a separate coupling, rather than presume that equality of the residual density implies closeness to the canonical cut.

\begin{lemma}[The two optimal residual samples]\label{lem:k5-two-residual-optimizers}
In the weighted sample of Theorem~\ref{thm:residual-turan-exact}, with $127$ nonempty types and $23$ empty slots, every maximum-weight triangle-free subgraph is a complete permitted cut of one of the following two forms:
\begin{enumerate}
\item all empty slots on one side and all nonempty types on the other;
\item exactly one empty slot on the side containing all nonempty types except the singleton type $s_*=\{23\}$, with the other $22$ empty slots and $s_*$ forming the second side.
\end{enumerate}
In both cases the weight is $u(1-u)$, where $u=\prod_{p\in S}(1-1/p)$.
\end{lemma}
\begin{proof}
First classify the optimal bipartite subgraphs. They retain every permissible edge between their two colors, since all edge weights are positive. The integer calculation in Theorem~\ref{thm:residual-turan-exact} already gives strict loss for $z\ge2$. For $z=0$ all nonempty-type scores $b_s$ in the proof of that theorem are strictly negative, so equality requires the empty choice of $F$. For $z=1$, the only positive scores are those of singleton types $\{17\},\{19\},\{23\}$, and no score is zero. These scores in increasing prime order, with the integer scaling of that theorem, are
\[
 49833866649600,\quad 162396140544000,\quad275709123993600.
\]
The constant is $-275709123993600$. Without $s_*$ even the sum of the other two positive scores leaves strict loss. With $s_*$ the constant is canceled, but the updated scores of both remaining positive types are strictly negative, because each is disjoint from $s_*$. All initially negative scores remain negative, since pair penalties are nonnegative. Thus $F=\{s_*\}$ is the unique equality choice for $z=1$.

It remains to show that every maximum triangle-free subgraph has one of these two forms, not merely that a bipartite maximum exists. Among its empty slots, any two nonadjacent twin classes can be merged by cloning one representative onto the other class without changing the edge weight: a strict difference of the weighted neighborhood sums would contradict maximality. No nonempty--nonempty edge is changed. As in Theorem~\ref{thm:color-coupled-turan}, the merges do not split any other twin class, and they terminate with one or two completely joined empty classes. By the strict compatible-neighbor mass inequality of Lemma~\ref{lem:dominant-universal-mass}, its proof applies to every such symmetrized maximum, making it bipartite. Moreover, when carrying out the merges, one may preserve the neighborhood on nonempty types of any specified empty slot, or the adjacency of two specified adjacent empty slots, simply by retaining their classes whenever possible. The classes of two adjacent protected slots can never be merged with each other.

Consequently the original graph on the nonempty types is either edgeless or exactly the permitted star from $s_*$ to the other nonempty types disjoint from it. In the edgeless case, two adjacent empty slots would survive to a symmetrized maximum with both empty classes nonempty. This would be the second form and would have a nonempty--nonempty edge, a contradiction. Thus all empty slots are independent and every mixed edge must be present. In the star case, preserve any chosen empty slot's neighborhood on nonempty types through the merges. The final graph must be of the second form, because its nonempty--nonempty edges are unchanged. Hence the chosen slot is adjacent either to $s_*$ alone or to every nonempty type other than $s_*$. This applies to each empty slot. Slots of the same kind are independent, since they have a common nonempty neighbor. The original graph is therefore bipartite, with all already specified edges permitted by the second partition pattern. All remaining permitted cross edges must be present at a maximum. The bipartite equality classification then forces exactly one slot adjacent to $s_*$ alone.
\end{proof}

\begin{theorem}[Global stability of the residual cut]\label{thm:k5-residual-global-stability}
Let $R$ be the labels prime to six in an interval $I$ of length $N$, and let $C_R$ be their coprimality cut separating labels meeting $S=\{5,7,11,13,17,19,23\}$ from those avoiding it. Put
\[
 \epsilon_N=\frac1{\log N\log\log N}.
\]
For any triangle-free spanning subgraph $J\subseteq H_I[R]$,
\[
 d_\triangle(J,C_R)
 \ll (e(C_R)-e(J))_++N^2\epsilon_N .
\]
More generally, let $G\subseteq H_I$ be any spanning $K_5$-free subgraph, and let $m$ count the missing host edges between the three classes $E,D,R$ of Corollary~\ref{cor:k5-saturated-prime-cuts}. Then
\begin{equation}\label{eq:k5-residual-stability}
 d_\triangle(G[R],C_R)
 \ll m+(e(C_R)-e(G[R]))_++N^2\epsilon_N .
\end{equation}
Here $d_\triangle$ is the number of edges in the symmetric difference, $t_+=\max(t,0)$, and all constants are absolute. In particular no assumption of proximity to a residual bipartition is needed.
\end{theorem}
\begin{proof}
Write $J=G[R]$ in the more general setting, and for a triangle-free $J$ on its own put $m=0$. We use the residual sample of Theorem~\ref{thm:residual-turan-exact}. In the general setting, Corollary~\ref{cor:k5-saturated-prime-cuts} proves that the probability of a triangle in the sample is $O(m/N^2+\epsilon_N)$, by a conditional extension of any sample triple to two auxiliary slots. In the triangle-free setting this probability is zero. Denote
\[
 r=\frac{m+(e(C_R)-e(J))_+}{N^2}+\epsilon_N.
\]
The expected sample weight is at least $u(1-u)-O(r)$ by the precise transfer identity \eqref{eq:residual-sample-transfer} and the estimate for $e(C_R)$ in that theorem. Among triangle-free sample graphs that are not either of the two maximizers in Lemma~\ref{lem:k5-two-residual-optimizers}, the weight is smaller by a fixed positive amount, because the sample host and its rational weights are fixed and there are finitely many graphs. The weight on non-triangle-free sample graphs is bounded by an absolute constant. It follows from the expectation bound and the triangle probability estimate that the probability of not being either of the two optimal samples is $O(r)$.

Let $\theta$ be the probability of the second optimal sample. For compatible residual types $s,t$ on $S$, let $x_{st}$ denote the proportion of the truncated-compatible pairs in $J$, using the full cutoff $Y=(\log N)/2$ as before. For each fixed permitted pair of sampled slots its adjacency probability equals $x_{st}+O(P_Y/N)$ by the type-counting argument of Theorem~\ref{thm:color-coupled-turan}. The coupling is invariant under permuting the $23$ empty slots: their colors are assigned with equal probability at each tail prime and their labels are drawn identically within their full types. Conditional on the second maximizing pattern its exceptional empty slot is therefore uniform. With $0$ the empty type and $s_*=\{23\}$ as above, we obtain
\[
 \begin{split}
 x_{00}&=2\theta/23+O(r),\\
 x_{0s_*}&=1-22\theta/23+O(r),\\
 x_{0t}&=1-\theta/23+O(r)\qquad (t\ne0,s_*),\\
 x_{s_*t}&=\theta+O(r)\qquad(t\ne0,s_*,\ s_*\cap t=\varnothing).
 \end{split}
\]
All other compatible nonempty--nonempty pairs have $x_{st}=O(r)$. The exceptional optimizer must now be eliminated using a different sample.

Take $28$ empty slots of unit weight, one slot of type $s_*$ and weight $1$, and one of the disjoint nonempty type $t=\{5\}$ and weight $27$. These $30$ mutually permissible slots can be jointly sampled by the primewise clique coupling at the tail primes $p\ge29$, since $30\le p+1$. Every pair has the same compatible-pair law for its stipulated types as above. The maximum weight of a triangle-free graph on the weighted slots is at most $28^2$ by weighted Tur\'an, because the total weight is $56$; the canonical residual cut attains the bound. In the general $K_5$-free setting, the identical conditional extension argument from Corollary~\ref{cor:k5-saturated-prime-cuts} applies to each triple of these slots: the triple has disjoint tail occupancies, can be extended by slots of small types $\{2\}$ and $\{3\}$ with the correct pair laws, and the probability of missing an auxiliary edge is $O(m/N^2+\epsilon_N)$. A union bound over the fixed set of triples gives the same upper bound on the probability of a triangle. Thus in both settings the weighted clique inequality is
\[
 \binom{28}2x_{00}+28x_{0s_*}+28\cdot27x_{0t}+27x_{s_*t}
 \le 28^2+O(r).
\]
Substitution of the preceding four type-pair formulas gives
\[
 28^2+\left(\frac{2\binom{28}2-28\cdot22-28\cdot27}{23}
                 +27\right)\theta+O(r)
 =28^2+\frac5{23}\theta+O(r).
\]
It follows that $\theta=O(r)$. Each compatible residual type-pair edge proportion therefore differs from that of the canonical cut by $O(r)$, with uniform constants because there are only finitely many small types. The sum over those pairs of their disagreement counts is $O(rN^2)$ in the truncated host. Passing to the true canonical cut changes at most $O(N^2\epsilon_N)$ edges, by the large-prime deletion estimate. This proves both assertions.
\end{proof}

\begin{corollary}[A neighborhood defined solely by the two initial prime cuts]\label{cor:k5-initial-localization}
Let $C_I^{(4)}$ be the canonical four-part coprimality cut and let $G\subseteq H_I$ be spanning and $K_5$-free. Define $m$ as in Theorem~\ref{thm:k5-residual-global-stability} and $d_I=|E(C_I^{(4)})\setminus E(G)|$. There exist absolute constants $\delta_0,c_0>0$ such that $m\le\delta_0N^2$ implies
\[
 \begin{split}
 e(G)&\le e(C_I^{(4)})-c_0d_I+O(N^2\epsilon_N),\\
 d_\triangle(G,C_I^{(4)})&\ll (e(C_I^{(4)})-e(G))_++N^2\epsilon_N .
 \end{split}
\]
In particular the sharp coefficient $38623373/(13934592\pi^2)$ holds in the class defined by this fixed positive missing-edge allowance on the initial prime cuts, without any prior restriction on the remaining graph.
\end{corollary}
\begin{proof}
Put $b=e(C_I^{(4)})-e(G)$. The canonical cut contains all host edges between $E,D,R$, and the host has no edges within $E$ or within $D$. Thus $e(C_R)-e(G[R])=b-m$. It follows from Theorem~\ref{thm:k5-residual-global-stability} that
\[
 d_\triangle(G,C_I^{(4)})=m+d_\triangle(G[R],C_R)
 \ll m+b_++N^2\epsilon_N .
\]
Let $\delta$ be the neighborhood constant from Corollary~\ref{cor:k5-local-interval}. Choose $\delta_0>0$ sufficiently small that $m\le\delta_0N^2$ and $b_+\le\delta_0N^2$ ensure $d_I\le\delta N^2$ for all sufficiently large $N$ by this bound. Apply Corollary~\ref{cor:k5-local-interval} to obtain the first inequality; its edit bound then gives the second. If instead $b_+>\delta_0N^2$, both inequalities hold upon decreasing $c_0$ and enlarging the implied constant, using $d_I,d_\triangle(G,C_I^{(4)})\le N^2/2$. The canonical cut attains the limiting coefficient and has $m=0$.
\end{proof}

This localizes the possible obstruction to the exact unrestricted five-clique-free coefficient: any asymptotically better sequence must omit a fixed positive density of the host edges between $E,D,R$, not just of cross edges in the full canonical cut. In addition, all sequences within the initial-prime neighborhood that attain the candidate density are asymptotically unique up to $o(N^2)$ edge edits.

\subsection{A quantitative reduction at an arbitrary initial prime cut}

The preceding exact residual problem is a special case of a general reduction. The number of retained initial prime classes need not be two, and the residual extremum need not already be known exactly. A weighted deletion of individual sample slots gives a quantitative estimate without a union bound over all residual cliques.

\begin{theorem}[Quantitative initial-prime reduction]\label{thm:initial-prime-reduction}
Fix $k\ge1$, write $p_1,\ldots,p_k$ for the first $k$ primes, and put
\[
 v_k=\prod_{i=1}^k(1-1/p_i),\qquad
 B_k=\frac3{\pi^2}\left(1-\prod_{i=1}^k\frac{p_i-1}{p_i+1}\right).
\]
Partition an interval $I$ of length $N$ into the $k$ least-prime classes $D_i$ ($p_i$ divides the label and no earlier prime does) and the residual class $R_k$ avoiding all the first $k$ primes. For $s\ge1$, the limit
\[
 h_{k,s}=\lim_{N\to\infty}\frac{\operatorname{ex}(H_I[R_k],K_{s+1})}{N^2}
\]
exists uniformly in the starting integer. Let $r\ge k+1$ and let $G\subseteq H_I$ be a spanning $K_{r+1}$-free graph. If $m$ counts missing host edges between the $k+1$ classes of this partition, set
\[
 \epsilon_N=\frac1{\log N\log\log N},\qquad
 \eta=\frac{m}{N^2}+\epsilon_N,\qquad a_k=\min(k,2).
\]
Then, uniformly in $r$ and in the starting integer, for sufficiently large $N$,
\begin{equation}\label{eq:initial-prime-reduction}
 \frac{e(G)}{N^2}\le B_k+h_{k,r-k}-\frac m{N^2}
       +O_k\left(\eta\log^{a_k}(2/\eta)\right).
\end{equation}
In particular the sharp limiting coefficient within the class of sequences having $m=o(N^2)$ is exactly $B_k+h_{k,r-k}$, attained asymptotically even with $m=0$. For a single initial prime the error in the reduction is only of order $\eta\log(2/\eta)$.
\end{theorem}
\begin{proof}
For $y\ge p_k$, let $\mathcal S$ be the primes $p_k<p\le y$, let $w_t$ be the ordinary product divisibility masses on $\mathcal S$, and put $u=w_\varnothing$ and $J_{k,y}=\prod_{p\in\mathcal S}(1-p^{-2})$. Define $F^{(k)}_s(y)$ by the finite weighted quotient optimization of Theorem~\ref{thm:arithmetic-turan-limit}, but on these conditional residual types, whose weights sum to one. For any fixed $y$ the relative masses in $R_k$ have this product law. The proof of that theorem applies without change to the allowed primes $p>p_k$: in the normalization by $N^2$ all objectives acquire the factor $v_k^2$, and large-prime deletion is bounded by the same absolute estimate on the entire interval. In detail, refinement of the prime cutoff decreases the unnormalized finite optimum, while retaining the old quotient and subdividing its classes by the new types multiplies its edge weight by the intervening product of $1-p^{-2}$. Complete-period realization and rounding for fixed cutoffs give uniform interval limits; passing to infinity in the two nested bounds proves existence of $h_{k,s}$ and
\begin{equation}\label{eq:prefix-rough-lower}
 h_{k,s}\ge v_k^2\frac{J_{k,\infty}}{J_{k,y}}F^{(k)}_s(y),
 \qquad J_{k,\infty}=\prod_{p>p_k}(1-p^{-2}).
\end{equation}
The argument includes $s=1$, when the optimum is zero.

We use a modified finite sample. Let $q$ be the least prime exceeding $y$, let $d=q+1-\pi(y)$, and take one slot of weight $w_t$ for each nonempty residual type $t$, plus $d$ empty slots of weight $u/d$. The residual slots are colored by their least occupied prime, with separate colors for the empty slots, as in Theorem~\ref{thm:color-coupled-turan}. Add $k$ auxiliary slots $a_j$ of small type exactly $\{p_j\}$ on all primes up to $y$, each with a separate color. There are exactly $q+1$ colors in all. At each prime $y<p\le Y=(\log N)/2$ independently choose a color with probability $1/(p+1)$ for each color, or no color otherwise; the slots of the chosen color occupy that prime. Sample a label independently and uniformly within the prescribed full type of each slot. For every permissible pair of residual slots, and every pair involving an auxiliary slot and a different slot (including another auxiliary slot), the tail law is the conditional compatible-pair law. Such pairs have distinct colors and disjoint small types, except for two empty residual slots, which still have distinct colors.

Build the sampled graph using edges of $G$ on permissible pairs. Weight residual edges by the product of the slot weights, with the factor $\beta=d/(d-1)\le2$ on empty--empty edges. Denote its residual total weight by $W$. Relative counting of each full type in $I$ has error $O(P_Y/N)$, where $P_Y=\prod_{p\le Y}p$; indeed each is a union of complete residue classes modulo $P_Y$, so this relative error is uniform even as $y$ varies. As in the transfer calculation in Theorem~\ref{thm:color-coupled-turan}, summation of the pair laws (including the $d(d-1)/2$ empty pairs with the factor $\beta$) gives
\[
 \frac{e(G[R_k])}{N^2}
 =v_k^2\frac{J_{k,Y}}{J_{k,y}}\mathbb E W+O(P_Y/N).
\]
The diagonal, which is never an edge, gives at most the same error. Here and below counting errors are uniform in the cutoff $p_k\le y\le Y$ and the number of colors allowed in $G$.

Let $m'$ count the missing interclass edges relative to the truncated host $H_I(Y)$. The large-prime deletion estimate gives $m'\le m+O(N^2\epsilon_N)$. The ordinary mass of the auxiliary small type $\{p_j\}$ is
\[
 \lambda_j=\frac{v_y}{p_j-1},\qquad v_y=\prod_{p\le y}(1-1/p).
\]
The ordinary mass of a residual small type $t$ in the full interval is $v_kw_t$. For an auxiliary slot and a particular residual slot of type $t$, their joint label law is bounded pointwise by
\[
 \frac{C}{N^2\lambda_jv_kw_t}
\]
on truncated-compatible pairs with the prescribed types. Indeed the pair-type law at each tail prime is the ordinary independent law conditioned on compatibility, whose normalizing product is at least $6/\pi^2$; the full-type counts are uniformly within a relative factor $1+O(P_Y/N)$ of their ordinary masses. The same reasoning bounds the law of an auxiliary pair $a_i,a_j$ by $C/(N^2\lambda_i\lambda_j)$. Let $m'_{jt}$ be the number of missing truncated edges between the stipulated auxiliary type $\{p_j\}$ and the residual type $t$. Let $m'_{ij}$ analogously count missing truncated edges between distinct auxiliary types. All these pairs are interclass, so the sums of these counts are at most $m'$.

If the auxiliary slots fail to form a clique, delete the whole residual sample. Otherwise delete just the residual slots having a missing edge to at least one auxiliary. The surviving graph is $K_{r-k+1}$-free: such a clique together with the $k$ auxiliary slots would give a $K_{r+1}$ in $G$. The total weight loss from a deleted residual slot is at most $2$ times its own weight, since the weights sum to one and $\beta\le2$. The expected loss in this deletion step, counting also the possible failure of the auxiliary clique, is at most
\[
 O\left(\sum_{j,t}w_t\frac{m'_{jt}}{N^2\lambda_jv_kw_t}
       +\sum_{i<j}\frac{m'_{ij}}{N^2\lambda_i\lambda_j}\right)
       \ll_k \eta\log^{a_k}(2y).
\]
In the first sum the $d$ equal empty slots have combined weight $w_\varnothing$, since their missing-edge probabilities are identical for each auxiliary type. For the second sum the total residual weight is at most one, and the sum is absent if $k=1$. Mertens' product estimate gives $1/v_y\ll\log(2y)$. This argument is independent of the number of small types: no lower bound on an individual $w_t$ is required.

The surviving graph, considered on the original slots with the deleted slots isolated, is bounded by the tilted finite optimum with $s=r-k$. The symmetrization and width argument of Theorem~\ref{thm:color-coupled-turan} applies to these residual types with this value of $d$ as well; its upper bound is $F^{(k)}_s(y)+u^2/(2(d-1))$. Since $k$ is fixed, $u=v_y/v_k$ and $d\asymp y$ as $y\to\infty$, the width is $O_k(1/(y\log^2(2y)))$, uniformly in $s$. Combining with \eqref{eq:prefix-rough-lower}, and replacing $J_{k,Y}$ by $J_{k,\infty}$ with error $O(\epsilon_N)$, gives
\[
 \frac{e(G[R_k])}{N^2}
 \le h_{k,r-k}
 +O_k\left(\frac1{y\log^2(2y)}
            +\eta\log^{a_k}(2y)+\epsilon_N+P_Y/N\right).
\]
For $\eta$ sufficiently small in terms of $k$, choose $y=\min(Y,1/\eta)\ge p_k$. If $y=Y$, the first error is $O(\epsilon_N)$, and otherwise it is $O(\eta)$. In both cases $\log(2y)\le\log(2/\eta)$. Also $P_Y/N=N^{-1/2+o(1)}=O(\epsilon_N)$. For $\eta$ bounded away from zero in terms of $k$, the claimed bound follows by increasing its constant, using $e(G)\le N^2/2$. This proves the asserted residual estimate.

Every $D_i$ is independent in the host, so all host edges outside $R_k$ are interclass. Their count is
\[
 \left(\frac3{\pi^2}-\frac{v_k^2 J_{k,\infty}}2\right)N^2
       +O_k(N^2\epsilon_N)=B_kN^2+O_k(N^2\epsilon_N)
\]
by complete-period counting and the same large-prime estimate. Exactly $m$ of these edges are missing. This proves \eqref{eq:initial-prime-reduction}. Conversely, take a maximum $K_{r-k+1}$-free graph on $R_k$ and retain every host edge between the classes. Any clique has at most one vertex in each $D_i$ and at most $r-k$ vertices in $R_k$, so the resulting graph is $K_{r+1}$-free with $m=0$, and its limiting coefficient is $B_k+h_{k,r-k}$.
\end{proof}

\begin{corollary}[The parity-saturated five-clique-free problem]\label{cor:k5-parity-reduction}
Let $h_{1,3}$ be the four-clique-free interval coefficient on odd labels, in the normalization by the square of the full interval length. The maximum limiting coefficient among five-clique-free subgraphs with asymptotically saturated even--odd cuts is exactly
\[
 \frac2{\pi^2}+h_{1,3}.
\]
For arbitrary missing even--odd edge count $m$, the excess over this coefficient is at most $O(\eta\log(2/\eta))$ in normalized edge density, where $\eta=m/N^2+\epsilon_N$. In particular, the candidate five-clique-free coefficient in this class is equivalent to the odd-label problem
\[
 h_{1,3}=\frac{10754189}{13934592\pi^2}.
\]
\end{corollary}
\begin{proof}
Use $k=1,r=4$ in Theorem~\ref{thm:initial-prime-reduction}. The canonical four-part construction on the full interval restricts to the three-part construction on odd labels given by the odd multiples of three and the two residual parts; it supplies at least the displayed candidate value of $h_{1,3}$ after subtraction of $2/\pi^2$. Equality of these two coefficients is precisely the stated equivalence.
\end{proof}

The exact odd-label four-clique-free coefficient is not asserted here. The reduction separates the obstruction in the parity-saturated class from the distinct problem of proving parity saturation for an unrestricted near-extremizer. At $k=2,r=4$, the exact residual calculation of Theorem~\ref{thm:residual-turan-exact} gives the known coefficient, and its fixed finite sample gives the stronger linear error in Corollary~\ref{cor:k5-saturated-prime-cuts}. Thus the new reduction applies even when no fixed finite saturation certificate for the smaller-clique problem is available.

\subsection{Two-source saturation and a global obstruction to improving the canonical cut}

Let $I=E\sqcup D\sqcup C\sqcup F$, where $E$ is the even class, $D$ the odd multiples of three, $C$ the labels prime to six meeting $S=\{5,7,11,13,17,19,23\}$, and $F$ the labels avoiding all these primes as well as two and three. The canonical four-part cut $C_I^{(4)}$ keeps all compatible interclass edges. Unlike the local saturation theorem, the following estimate controls the two possible sources of additional edges separately even for subgraphs far from that cut.

\begin{theorem}[Separate global bounds on the two sources of additional edges]\label{thm:k5-two-source}
Let $G\subseteq H_I$ be spanning and $K_5$-free, let $m_{AB}$ count the missing host edges between distinct classes $A,B\in\{E,D,C,F\}$, and write $g_C=e(G[C])$, $g_F=e(G[F])$. Uniformly in the interval start, these quantities satisfy
\begin{equation}\label{eq:k5-two-source-table}
 \begin{pmatrix}g_C\\g_F\end{pmatrix}
 \le\frac1{1000}
 \begin{pmatrix}
  989&444&950&525&257&231\\
  991&991&991&452&395&642
 \end{pmatrix}
 \begin{pmatrix}
 m_{DC}\\m_{DF}\\m_{CF}\\m_{EC}\\m_{ED}\\m_{EF}
 \end{pmatrix}
 +O(N^2\epsilon_N),
 \qquad \epsilon_N=\frac1{\log N\log\log N},
\end{equation}
componentwise. Moreover, for every $K_4$-free subgraph on the odd labels, the same two inequalities hold with only the first three columns, without any hypothesis on an even class. All constants are absolute.
\end{theorem}
\begin{proof}
We give a finite rational coupling and its transfer to actual intervals. Let $w_s$ be the ordinary product weight of type $s\subseteq S$, with $u=w_\varnothing$; write $D_s=\prod_{p\in s}(1-1/p)$ and $J_S=\prod_{p\in S}(1-p^{-2})$. Thus $\sum_{t:t\cap s=\varnothing}w_t=D_s$ and $u=331776/676039$. For the auxiliary even vertex we use only the even labels avoiding three, denoted by $E'$. On these small types the ordinary interval masses of a type $s$ in $C$ or $F$ are $w_s/3$, those in $D$ are $w_s/6$, and those in $E'$ are $w_s/3$. The $w_s$ coordinate is the type on $S$ in each case. The class $C$ has $s\ne\varnothing$, and the class $F$ has $s=\varnothing$.

For all the samplings below, after specifying the five small types, use the five-slot primewise clique coupling of Lemma~\ref{lem:primewise-clique-coupling} for $23<p\le Y=(\log N)/2$ and independently select uniformly within each resulting full type in $I$. The five prescribed small types are pairwise compatible, as will follow from the construction. For the odd-label assertion omit the auxiliary even slot; the four other slots retain exactly the required compatible-pair marginals. For either assertion, if the prescribed source pair is an edge of $G$, at least one of the remaining pairs of slots must be missing from $G$, since otherwise their labels would constitute the forbidden clique. Every remaining pair is interclass. This is true also if labels coincide, because all pairs in a graph clique must be edges.

For any pair of stipulated small types with ordinary interval masses $a,b$, its edge or missing-edge probability equals the corresponding normalized count divided by $abN^2J_{23,Y}$, up to $O(P_Y/N)$, where $J_{23,Y}=\prod_{23<p\le Y}(1-p^{-2})$ and $P_Y=\prod_{p\le Y}p$. Here missing edges are counted in $H_I(Y)$, and unordered same-type counts are doubled. This is the uniform relative full-type count and pair-law calculation of Theorem~\ref{thm:color-coupled-turan}; all small types belong to a fixed finite set. Consequently we may multiply a source inequality by its ordinary type-pair weight, sum over the small types, and compare the resulting coefficients with the ordinary interclass pair weights. The common factor $N^2J_{23,Y}$ restores actual counts, with error $O(P_YN)$; the missing-edge counts in $H_I(Y)$ differ from those in $H_I$ by at most $O(N^2\epsilon_N)$. The substituted $E'$ missing counts are at most the corresponding $E$ counts, since $E'\subseteq E$. This explains why it suffices to prove the coefficient comparisons in the finite ordinary product model.

\emph{First source: $C$--$C$.} Use an ordered pair of disjoint nonempty types $s,t$, with weight $w_sw_t$ before multiplication by $(1/3)^2/2=1/18$ to count unordered pairs. The two auxiliary types in $D$ and $E'$ will be $z$ and $e$, respectively; the auxiliary type in $F$ is empty. The following rules at each prime of $S$ are independent. If that prime occupies either source, it occupies neither auxiliary. Otherwise assign it to $z$ with probability $q_p$, where
\[
 \begin{array}{c|rrrrrrr}
 p&5&7&11&13&17&19&23\\\hline
 1000q_p&326&194&109&89&66&58&44
 \end{array}
\]
and, if it was not assigned to $z$, assign it to $e$ with probability $2/(2p-5)$. The remaining outcome assigns it to neither. Let $\omega(s,t,z,e)$ be the resulting unnormalized weight, with the source weight $w_sw_t$ included and with $s,t$ required nonempty and disjoint. Denote its marginals by subscripts, for example $\omega_{s,z}=\sum_{t,e}\omega(s,t,z,e)$.

By symmetry between the source slots, the coefficient ratios, relative to the relevant interclass pair weights, are exactly
\[
 \begin{array}{c|cccccc}
 &DC&DF&CF&EC&ED&EF\\\hline
 CC&
 \dfrac{2\omega_{s,z}}{w_sw_z}&
 \dfrac{\omega_z}{uw_z}&
 \dfrac{D_s-u}{u}&
 \dfrac{\omega_{s,e}}{w_sw_e}&
 \dfrac{\omega_{z,e}}{w_zw_e}&
 \dfrac{\omega_e}{2uw_e}
 \end{array}
\]
for the indicated types. For example, two $D$--$C$ pairs arise per source, and their ordinary weight is $w_sw_z/18$ for a stipulated pair, while two $E'$--$C$ pairs have individual weight $w_sw_e/9$. Summation over the other source type accounts for the numerator of each coefficient. The $C$--$F$ comparison follows directly from $\sum_{t\ne\varnothing,t\cap s=\varnothing}w_t=D_s-u$. These ratios are all bounded by the first row of \eqref{eq:k5-two-source-table} divided by $1000$. The exact rational checks are described below.

\emph{Second source: $F$--$F$.} Both source types are empty, with combined ordinary unordered weight $u^2/18$. We require a probability distribution $Q(z,t)$ on disjoint types $z,t$, $t\ne\varnothing$, for the auxiliary $D$ and $C$ slots. Its two marginals are denoted by $Q_D,Q_C$. In particular a useful sufficient set of bounds is
\[
 Q_D(z)\le\rho\frac{w_z}{2u},\qquad
 Q_C(t)\le\rho\frac{w_t}{u},\qquad
 Q(z,t)\le\rho\frac{w_zw_t}{u^2},
 \qquad \rho<\frac{991}{1000}.
\]
Here is a precise rational construction. Encode types by the seven bits in increasing prime order, put $M=\prod_{p\in S}p$, $W_s=Mw_s$, and $U=Mu$. Form a directed network with source, the $128$ vertices $z$, the $127$ vertices $t\ne\varnothing$, and sink. The source--$z$ capacity is $100UW_z$, the $z$--$t$ capacity is $200W_zW_t$ when $z\cap t=\varnothing$ and there is no arc otherwise, and the $t$--sink capacity is $200UW_t$. The deterministic integral flow in the verifier below has total
\[
 L=67217756221440000,\qquad
 \frac{L}{200U^2}=\frac{3683633}{3649536}.
\]
Normalize its arc flows from $z$ to $t$ by $L$ to obtain $Q$. The three capacity comparisons prove the stated bounds with $\rho=3649536/3683633$. No maximum-flow theorem about the optimum value is required: a feasible flow of this size suffices.

Conditional on $(z,t)$, choose the $E'$ auxiliary type $e$ by independent ordinary occupations $1/p$ on primes not in $z\cup t$, avoiding $z\cup t$ completely. Denote this joint law on $(z,t,e)$ by $Q'$, with marginals indicated as before. The six coefficient ratios are now
\[
 \begin{array}{c|cccccc}
 &DC&DF&CF&EC&ED&EF\\\hline
 FF&
 \dfrac{u^2Q(z,t)}{w_zw_t}&
 \dfrac{2uQ_D(z)}{w_z}&
 \dfrac{uQ_C(t)}{w_t}&
 \dfrac{u^2Q'_{e,t}}{2w_ew_t}&
 \dfrac{u^2Q'_{e,z}}{w_ew_z}&
 \dfrac{uQ'_e}{w_e}
 \end{array}
\]
since there are two source--$D$, two source--$C$ and two source--$E'$ pairs, and one pair of each kind between the auxiliaries. The capacities handle the first three columns; the last three are finite rational comparisons for the stipulated flow and conditional choice. They give the second row of \eqref{eq:k5-two-source-table}.

For reproducibility, \texttt{verify\_two\_source291.py} verifies all twelve coefficient bounds using exact integer or rational arithmetic. In the first construction its recursion uses the five per-prime possibilities (first source, second source, $D$, $E'$, none), with common denominator $p^2\cdot1000(2p-5)$ and respective numerators
\[
 \begin{array}{l}
 (p-1)1000(2p-5),\\
 (p-1)1000(2p-5),\\
 (p-1)^2(1000q_p)(2p-5),\\
 2(p-1)^2(1000-1000q_p),\\
 (p-1)^2(1000-1000q_p)(2p-7).
 \end{array}
\]
The recursion discards the outcomes lacking either nonempty source, adds the remaining products to each of the specified marginals, and checks the displayed ratios for every compatible type pair. In the second construction the program constructs the integral flow by successive augmentations along the level graphs in increasing slot order, independently checks all capacities, conservation and total flow, and computes the $E'$ marginal contributions with denominator $LM$. For a given compatible triple $(z,t,e)$, the remaining numerator multiplier is $\prod_{p\in z\cup t}p\prod_{p\notin z\cup t\cup e}(p-1)$, times its arc flow. It checks the second row by multiplying denominators in all comparisons. Thus only a fixed seven-prime computation is needed, with no optimization over interval graphs, no floating-point premise, and no assumption of near-extremality.

Applying the source-edge implication to each sampling, the finite coefficient bounds yield \eqref{eq:k5-two-source-table} by the transfer at the beginning of the proof. For the odd-label assertion use the same small-type laws, discard the even slot, and charge only the other five pairs for a source edge; there cannot be a clique of size four on the retained slots. This gives precisely the first three columns.
\end{proof}

\begin{corollary}[Global restrictions on counterexamples to the candidate coefficient]\label{cor:k5-two-source-obstruction}
Let $m=m_E+m_O$, where $m_E=m_{EC}+m_{ED}+m_{EF}$ and $m_O=m_{DC}+m_{DF}+m_{CF}$. Put $\Delta=e(G)-e(C_I^{(4)})$. Under the full hypotheses of Theorem~\ref{thm:k5-two-source},
\[
 \begin{split}
 g_C&\ge\Delta+\tfrac9{1000}m-O(N^2\epsilon_N),\\
 g_F&\ge\Delta+\tfrac{11}{1000}m-O(N^2\epsilon_N),\\
 \Delta&\le-\tfrac{23}{1000}m_E+\tfrac{980}{1000}m_O
                +O(N^2\epsilon_N).
 \end{split}
\]
Consequently, in each of the following classes the sharp limiting coefficient is $38623373/(13934592\pi^2)$:
\begin{enumerate}
\item subgraphs in which either $C$ or $F$ induces only $o(N^2)$ edges, without requiring saturation of either initial prime cut;
\item subgraphs satisfying $m_O\le m_E/50+o(N^2)$, without restricting the internal edge sets of $C$ and $F$.
\end{enumerate}
In the odd-label $K_4$-free problem the same one-source restriction gives the exact limiting coefficient $10754189/(13934592\pi^2)$ if either $C$ or $F$ induces only $o(N^2)$ edges.
\end{corollary}
\begin{proof}
There are no host edges within $E$ or $D$, so $\Delta=g_C+g_F-m$. The two rows of \eqref{eq:k5-two-source-table} individually bound the corresponding source by $989m/1000$ and $991m/1000$, up to the error. Their sum has coefficients at most $977/1000$ on even interclass missing edges and $1980/1000$ on odd interclass missing edges. This gives the three inequalities. In the first class, use the estimate for the other source and the identity for $\Delta$. In the second class, the last inequality gives $\Delta\le-(23-980/50)m_E/1000+o(N^2)\le o(N^2)$. The canonical cut is admissible in both cases, and its coefficient was computed in Theorem~\ref{thm:interval-k5-bracket}. The odd-label assertion follows by the identical argument for the first three columns and the canonical three-part cut restricted to the odd labels, whose coefficient is obtained by subtracting $2/\pi^2$.
\end{proof}

In particular, an asymptotically strictly better five-clique-free sequence must introduce a positive quadratic number of edges in \emph{both} residual classes $C,F$, and cannot concentrate its missing interclass edges on the parity cut. This restricts the unrestricted extremal problem globally; it does not prove that a simultaneous deformation of both sources is impossible.

\subsection{Joint charging and the mixed compatible-quartet obstruction}

The separate bounds of Theorem~\ref{thm:k5-two-source} can be replaced by a simultaneous bound with a single interaction term. This term has the interpretation of a joint source-edge event, without reference to the missing interclass edges.

For this subsection put
\[
 T=\sum_{\substack{0<s<t\\s\cap t=\varnothing}}w_sw_t
   =\frac{J_S-2u+u^2}{2},\qquad
 A_I=\frac{N^2J_{23,Y}}9T,\qquad B_I=\frac{N^2J_{23,Y}}{18}u^2,
\]
using the type notation of Theorem~\ref{thm:k5-two-source}, and $Y=(\log N)/2$. For sufficiently large $N$, sample four slots, two in $C$ and two in $F$. Choose the two $C$ small types $s<t$ with probability $w_sw_t/T$ over disjoint nonempty types, and prescribe the empty small type for both $F$ slots. At tail primes $23<p\le Y$ use the four-slot compatible-pair coupling and select labels within their full types as before. Let $X$ be the indicator that the two $C$ labels form an edge of $G$, and $Z$ the corresponding indicator for the two $F$ labels. Define the nonnegative interaction
\[
 \mathcal I_I(G)=A_I\mathbb E(XZ).
\]
In particular, the marginal laws give $A_I\mathbb E X=g_C+O(P_YN)$ and $B_I\mathbb E Z=g_F+O(P_YN)$, where $P_Y=\prod_{p\le Y}p$. The normalization is by the full interval length, also when $G$ is restricted to the odd labels.

\begin{theorem}[Joint two-source charging inequality]\label{thm:k5-joint-charge}
With the notation and hypotheses of Theorem~\ref{thm:k5-two-source}, one has
\begin{equation}\label{eq:k5-joint-charge}
 g_C+g_F\le
 \frac{993}{1000}(m_{DC}+m_{DF}+m_{CF})
 +\frac{565m_{EC}+449m_{ED}+682m_{EF}}{1000}
 +\mathcal I_I(G)+O(N^2\epsilon_N).
\end{equation}
For a $K_4$-free graph on the odd labels the same inequality holds with the even terms omitted. All constants are absolute.
\end{theorem}
\begin{proof}
Use two auxiliary slots, one in $D$ of small type $z$ on $S$ and one in $E'$ of small type $e$ on $S$, where $E'$ is the even class avoiding three. The types $s,t,z,e$ will be disjoint, with the two $F$ slots empty. Use the six-slot primewise coupling on the tail; its marginal law on the four source slots is exactly the law defining $\mathcal I_I(G)$, independently of the two auxiliary small types. In the odd-label case omit the even auxiliary slot.

We first give the required elementary weighted inequality on these six slots. Write $C_1,C_2,F_1,F_2$ for the source slots, and let nonnegative numbers $\alpha,\beta,h_1,h_2$ satisfy
\begin{equation}\label{eq:k5-joint-local-weights}
 \alpha\le\beta\le2\alpha,\qquad
 \alpha/2\le h_1,h_2\le\alpha,\qquad h_1+h_2=\beta .
\end{equation}
Assign costs to the missing interclass pairs as follows:
\[
 \begin{array}{c|ccccc}
 \text{pair}&D E'&D C_i,\ E'C_i&D F_j,\ E'F_j&C_i F_j\\\hline
 \text{cost}&\beta&\alpha&\beta&h_i
 \end{array}
\]
where $i,j\in\{1,2\}$ and even pairs are omitted in the odd-label case. Let $L$ be the sum of the costs of all missing interclass pairs in the sample. Then
\begin{equation}\label{eq:k5-joint-local}
 \alpha X+\beta Z\le L+\alpha XZ .
\end{equation}
To see this, suppose $X=1,Z=0$. If a missing pair lies between the classes among the slots $D,E',C_1,C_2$, its cost is at least $\alpha$. Otherwise each of $F_1,F_2$ has a missing pair to these slots, since adjoining either one by itself would give a $K_5$. Each such pair costs at least $\alpha/2$. If $X=0,Z=1$, the symmetric argument with the $C$ slots gives either a cost at least $\beta$ among $D,E',F_1,F_2$, or two costs at least $h_1,h_2$, with sum $\beta$. Finally if $X=Z=1$, a missing pair among $D,E',F_1,F_2$ already costs $\beta$. If there is none, all missing pairs are incident with a $C$ slot, and each of $C_1,C_2$ must have a missing pair: otherwise deleting the other $C$ slot leaves a clique of size five. Because the $C$ source edge is present, the two missing pairs are distinct, and their sum of costs is at least $h_1+h_2=\beta$. This proves \eqref{eq:k5-joint-local} in all four cases. Omitting $E'$ makes the very same argument with cliques of size four.

We next specify the rational mixtures of these inequalities. The file \texttt{k5\_joint292.json} has one common denominator $D_0=10^9$ and 1969 rows $(s,t,z,r_{00},r_{01},r_{10},r_{11})$, with $s<t$ disjoint nonempty source types and $z$ disjoint from both. Its four $r$'s are nonnegative integers. In a row put
\[
 \begin{split}
 \alpha&=(r_{00}+r_{01}+r_{10}+r_{11})/D_0,\\
 h_1&=(r_{00}+r_{01}+2r_{10}+2r_{11})/(2D_0),\\
 h_2&=(r_{00}+2r_{01}+r_{10}+2r_{11})/(2D_0),\qquad
 \beta=h_1+h_2 .
 \end{split}
\]
Thus the local constraints \eqref{eq:k5-joint-local-weights} hold automatically. Conditional on the row, choose $e$ by independent occupations $1/(p-2)$ at primes of $S$ unused by $s,t,z$, and avoid all the used primes. Multiply \eqref{eq:k5-joint-local} by the ordinary unordered source weight $w_sw_t/9$ times the probability for $e$ under this choice, and sum all such inequalities.

Here are the exact certificate properties and comparisons. They can all be checked with the supplied standard-library program \texttt{verify\_k5\_joint292.py}, independently of any optimization routine:
\begin{enumerate}
 \item Every unordered disjoint nonempty pair $(s,t)$ occurs, and the sum of $\alpha$ over its rows is exactly one. There are 966 such pairs. Moreover $\sum_{s,t,z}w_sw_t\beta\ge u^2/2$. In fact the excess of this last sum over $u^2/2$ is $1799504424/9818976610802734375$.
 \item On normalizing the summed coefficients of interclass missing edges by their ordinary type-pair weights, the following bounds hold for every permissible stipulated type pair:
 \[
  \begin{array}{c|rrrrrr}
  &DC&DF&CF&EC&ED&EF\\\hline
  1000\text{ times bound}&993&993&993&565&449&682.
  \end{array}
 \]
 For clarity, after removing the common $1/9$ source factor, the $DC$ coefficient on $(s,z)$ is the sum of the $w_sw_t\alpha$ terms over rows containing the indicated source $s$ and auxiliary $z$; its capacity is $w_sw_z/2$. The $DF$ coefficient on $z$ sums $2w_sw_t\beta$ with capacity $uw_z/2$. The $CF$ coefficient on $s$ sums $2w_sw_t h_i$ for that source slot with capacity $uw_s$. The $EC,ED,EF$ coefficient sums are obtained from the same costs after including the conditional probabilities for $e$; their capacities are $w_ew_s$, $w_ew_z/2$, and $uw_e$, respectively. Here the even capacities refer to $E'$, which suffices since the missing edges so counted are a subset of the corresponding even missing edges.
\end{enumerate}
To verify the comparisons using only integers, put $M=\prod_{p\in S}p$, $W_s=Mw_s$, $U=Mu$, and $Q_S=\prod_{p\in S}(p-2)$. Multiply the four row weights by $2D_0$ and the source factors by $M^2$. For the even type $e$ multiply further by the conditional numerator
\[
 \prod_{p\in s\cup t\cup z}(p-2)\,
 \prod_{p\notin s\cup t\cup z\cup e}(p-3)
\]
with denominator $Q_S$. This is just the product of the stipulated occupation probabilities, with numerator one for every occupied unused prime. Summing the resulting integers and comparing to the capacities gives the six bounds above. Thus the certificate involves only the seven small primes and rational inequalities, not a finite interval search.

Now transfer to $I$ as in the proof of Theorem~\ref{thm:k5-two-source}. The pair marginals show that summing the $\alpha X$ term gives $g_C$ after multiplication by $N^2J_{23,Y}$, up to $O(P_YN)$. The summed $\beta Z$ term gives at least $g_F-O(P_YN)$ since the $F$ pair law is identical in each row and the $\beta$ total is at least $u^2/2$. The term with $\alpha XZ$ gives exactly $\mathcal I_I(G)$, since the $\alpha$ row sums are one and the four-source marginal is independent of the auxiliary small types. The missing-edge comparisons give the right side of \eqref{eq:k5-joint-charge}, initially with missing edges counted relative to the truncated host. The large-prime deletion estimate and $P_Y/N=O(\epsilon_N)$ give the asserted error when replacing that host by $H_I$. The odd-label proof uses the first three comparisons and the same interaction.
\end{proof}

The interaction admits two useful independent descriptions. First, it is close to the product of the two source densities when regarded in its natural compatible-pair sampling law. Second, only host-compatible choices of both source edges contribute to it, apart from a vanishing large-prime error.

\begin{theorem}[Spectral and counting bounds on the source interaction]\label{thm:k5-joint-interaction}
Let $x=\mathbb E X$ and $y=\mathbb E Z$ in the defining sampling law above. Then
\begin{equation}\label{eq:k5-joint-spectral}
 \left|\frac{\mathcal I_I(G)}{A_I}-xy\right|
 \le\frac1{14}\sqrt{x(1-x)y(1-y)}.
\end{equation}
Let $Q_I(G)$ count choices of an edge of $G[C]$ and an edge of $G[F]$ whose four distinct endpoints are pairwise coprime (the four crossing pairs need not be edges of $G$). Uniformly over arbitrary spanning subgraphs $G$ of the host,
\begin{equation}\label{eq:k5-joint-quad}
 \mathcal I_I(G)\ll \sqrt{Q_I(G)}+N^2\epsilon_N .
\end{equation}
Neither bound requires a clique-freeness assumption.
\end{theorem}
\begin{proof}
At a tail prime $p$, record only the union-occupation indicators $U_p,V_p$ of the two pairs of slots. Each union has marginal Bernoulli parameter $q=2/(p+1)$, and they never occur together. Conditional on the two union indicators, the assignments to slots within each pair are independent uniform choices of which slot receives the prime, whenever it is assigned. Choices at different primes are independent. Moreover the small $C$ types and the chosen labels within full types are sampled independently of the other pair conditional on its union coordinates. Thus the two source indicators are conditionally independent given the two vectors of union indicators; their conditional expectations are functions of their respective vectors alone.

For a single coordinate the reversible transition operator on the two union states has eigenvalues $1$ and $-q/(1-q)=-2/(p-1)$. Consequently its tensor product over $23<p\le Y$, between the two union vectors, has operator norm at most $2/(29-1)=1/14$ on the subspace of functions of mean zero. Conditional expectation cannot increase variance, so applying this operator bound to the centered conditional expectations of $X,Z$ gives \eqref{eq:k5-joint-spectral}.

For the counting estimate, compare this joint law on the two pairs with the product of their separate marginal laws. The density ratio depends only on the union indicators and is a product over the tail primes. At one prime its second moment under the independent union law equals
\[
 1+\left(\frac{q}{1-q}\right)^2
 =1+\frac4{(p-1)^2}.
\]
Indeed the allowed states have ratios $(1-2q)/(1-q)^2$, $1/(1-q)$ and $1/(1-q)$, and the joint-occupation state has ratio zero. Hence the full density has uniformly bounded $L^2$ norm, by convergence of $\sum_p(p-1)^{-2}$. The conditional choices within each pair have the same laws under the joint and independent pair models, so this bound also applies to the sampled label pairs.

Each separate marginal law assigns probability $O(N^{-2})$ to a specified compatible pair of labels: this is the full-type counting argument with fixed small types and the compatible-pair tail law. Consequently the independent pair law gives probability $O(Q_I(G)/N^4)$ to the event that both source edges are present and all four crossing pairs are true host edges, with a bounded factor for slot orientations. Cauchy--Schwarz bounds the probability of this event under the joint law by $O(\sqrt{Q_I(G)}/N^2)$. Every crossing pair in the joint law is truncated-compatible, and the probability that any one of the four pairwise coprimality conditions fails at a prime beyond $Y$ is $O(\epsilon_N)$, by the same relative pair-counting and large-prime deletion estimates (the small-type law is fixed). Thus $\mathbb E(XZ)\ll \sqrt{Q_I(G)}/N^2+\epsilon_N$. Since $A_I=O(N^2)$, this proves \eqref{eq:k5-joint-quad}.
\end{proof}

\begin{corollary}[Sparse mixed-quartet saturation and stability]\label{cor:k5-joint-sparse}
For a spanning $K_5$-free subgraph of $H_I$ with $Q_I(G)=o(N^4)$, the sharp upper limiting coefficient is
\[
 \frac{38623373}{13934592\pi^2}.
\]
Within this class, a sequence attaining the coefficient is within $o(N^2)$ edge edits of the canonical cut. The same statements hold for the odd-label $K_4$-free problem, with coefficient $10754189/(13934592\pi^2)$ and its canonical three-part cut.

More quantitatively, in the full problem with $m_E,m_O$ as in Corollary~\ref{cor:k5-two-source-obstruction}, one has
\begin{equation}\label{eq:k5-joint-deficit}
 e(G)-e(C_I^{(4)})\le
 -\frac7{1000}m_O-\frac{318}{1000}m_E
 +O\!\left(\sqrt{Q_I(G)}+N^2\epsilon_N\right).
\end{equation}
In particular the same sharp coefficient holds, without any restriction on the interclass missing edges or on the total source sizes, if every edge of each of $G[C]$ and $G[F]$ has an endpoint divisible by a common prime $p>23$. An asymptotically strictly better coefficient would require a positive density of mixed host-compatible quartets.
\end{corollary}
\begin{proof}
Subtract $m_E+m_O$ from \eqref{eq:k5-joint-charge}, use $e(G)-e(C_I^{(4)})=g_C+g_F-m_E-m_O$, and apply \eqref{eq:k5-joint-quad}. This proves \eqref{eq:k5-joint-deficit}. When $Q_I(G)=o(N^4)$, the canonical cut attains the coefficient (with $Q_I=0$); for an attaining sequence the inequality forces $m_E+m_O=o(N^2)$ and the edge-count identity then gives $g_C+g_F=o(N^2)$. Their sum is the symmetric-difference size. The odd-label case follows from the first three columns, with the same proof. In the common-prime example, choosing one edge from each source would necessarily give a crossing pair with common divisor $p$, so $Q_I(G)=0$. Finally if the excess is at least $\delta N^2$ for fixed $\delta>0$ along a sequence, \eqref{eq:k5-joint-deficit} implies $Q_I(G)\gg_\delta N^4$.
\end{proof}

The joint estimate isolates a single mixed compatible-quartet interaction as the remaining obstacle to this charging method. In particular it is not enough for a possible improvement to use both internal edge sets in large numbers: their endpoints must also admit jointly compatible choices in large numbers. The theorem does not rule out such a joint interaction of positive density in an arbitrary five-clique-free subgraph.

\subsection{Charging only the missing cross pairs between the residual classes}

A different weighting of the same six-slot coupling gives a global saturation criterion involving only the cut between $C$ and $F$. It also distinguishes a compatible quartet containing both source edges from one which has at least one missing crossing edge.

\begin{lemma}[A local cross-pair charging rule]\label{lem:k5-cross-pair-charging}
Let $r\ge3$ and let a $K_{r+1}$-free graph on $r+2$ slots be partitioned into two pairs $C_1,C_2$ and $F_1,F_2$ and $r-2$ singletons, including a distinguished singleton $D$. Let $X,Z$ indicate the edges within the two pairs. For $0<\alpha\le\beta\le2\alpha$, assign a cost of $\alpha$ to each missing edge $DC_i$ and a cost of $\beta$ to every other missing interclass edge. If $L'$ is their sum, then
\[
 \alpha X+\beta Z\le L'.
\]
\end{lemma}
\begin{proof}
When $X=1,Z=0$, take all the singleton slots, both $C$ slots and one $F$ slot. Their $r+1$ vertices must have a missing interclass edge, whose cost is at least $\alpha$. When $X=0,Z=1$, the analogous test using either $C$ slot gives the required $\beta$ if any missing interclass pair has that cost. Otherwise all missing interclass pairs are incident with $D$ and a $C$ slot, and both $DC_i$ must be missing; their combined cost is $2\alpha\ge\beta$. When $X=Z=1$, there must be at least two missing interclass pairs, for deleting an endpoint of a sole missing pair would give a clique of size $r+1$. Moreover at least one missing pair has cost $\beta$: if all the missing pairs were $DC_i$, deleting $D$ would leave a clique of size $r+1$. The total cost is therefore at least $\alpha+\beta$. The case $X=Z=0$ is immediate.
\end{proof}

For a spanning subgraph $G$ of $H_I$, let $Q_I^{\mathrm{miss}}(G)$ count choices of an edge of $G[C]$ and an edge of $G[F]$ whose four distinct endpoints are pairwise coprime, but for which at least one of the four crossing pairs between $C$ and $F$ is not an edge of $G$. This is a subcount of $Q_I(G)$; the latter does not impose the missing-edge condition.

\begin{theorem}[Global saturation controlled by the residual cross pairs]\label{thm:k5-residual-cross-saturation}
With the setting and notation of Theorem~\ref{thm:k5-two-source}, write $\Delta=e(G)-e(C_I^{(4)})$ and $\epsilon_N=1/(\log N\log\log N)$. Every spanning $K_5$-free subgraph satisfies
\begin{align}
 \Delta\le {}&\frac{1449m_{CF}-7(m_{DC}+m_{DF})
                 -208m_{EC}-551m_{ED}-318m_{EF}}{1000}
                 +O(N^2\epsilon_N),\label{eq:k5-cross-linear}\\
 \Delta\le {}&-\frac{7(m_{DC}+m_{DF}+m_{CF})
                 +208m_{EC}+551m_{ED}+318m_{EF}}{1000}
                 +O\bigl(\sqrt{Q_I^{\mathrm{miss}}(G)}+N^2\epsilon_N\bigr).
                 \label{eq:k5-cross-quartets}
\end{align}
The implied constants are absolute and uniform in the interval start. For $K_4$-free subgraphs on the odd labels, the same inequalities apply with the terms involving $E$ omitted and with $\Delta$ measured relative to the canonical three-part cut on those labels.
\end{theorem}
\begin{proof}
Use the rational rows and the six-slot sample of Theorem~\ref{thm:k5-joint-charge}, with its four source slots, auxiliary slots $D,E'$ and local weights $\alpha,\beta,h_1,h_2$ satisfying \eqref{eq:k5-joint-local-weights}. Let $L$ be the original local sum of costs of missing interclass pairs, as in \eqref{eq:k5-joint-local}. Raise the costs of $E'C_i$ from $\alpha$ to $\beta$, and those of $C_iF_j$ from $h_i$ to $\beta$. All other costs remain the same. The new sum $L'$ is exactly the cost in Lemma~\ref{lem:k5-cross-pair-charging}, so $\alpha X+\beta Z\le L'$. The rule is also valid if the auxiliary even slot is omitted, by taking $r=3$ in that lemma.

For the first bound, sum the new local inequality with exactly the row coefficients and the conditional law for $e$ used in Theorem~\ref{thm:k5-joint-charge}. The total source coefficients are unchanged, and all interclass capacity comparisons except those for $EC,CF$ are unchanged as well. With the integer notation $W_s,U,Q_S,D_0$ of that proof, the $EC$ comparison now uses $\beta$ instead of $\alpha$ in each row; the $CF$ comparison uses $\beta$ in place of each of $h_1,h_2$. The resulting maximum ratios over all permissible pairs of types are
\[
 \begin{array}{c|c|c}
 \text{pair class}&\text{maximum coefficient ratio}&\text{rational upper bound}\\\hline
 EC&6793805429409288149/8588349000000000000&792/1000\\
 CF&169252293048403/69120000000000&2449/1000 .
 \end{array}
\]
The supplied exact-integer verifier \texttt{verify\_k5\_residual\_cross324.py} uses the data \texttt{k5\_joint292.json}, checks the row normalization and all six capacity bounds, and recomputes these two maxima. More explicitly, for a stipulated $CF$ type $s$ sum $2w_sw_t\beta$ over its source rows and divide by $uw_s$; for a stipulated $EC$ type pair $(e,s)$ sum $w_sw_t\beta$ times the conditional probability of $e$ and divide by $w_e w_s$. Here the $1/9$ source factor has already been canceled against the corresponding ordinary pair masses. All comparisons are rational as in the earlier verifier. The unchanged four bounds are $993/1000$ on each of $DC,DF$, $449/1000$ on $ED$, and $682/1000$ on $EF$.

The same pair-law transfer proves
\[
 g_C+g_F\le\frac{993(m_{DC}+m_{DF})+2449m_{CF}
                   +792m_{EC}+449m_{ED}+682m_{EF}}{1000}
               +O(N^2\epsilon_N).
\]
The $E'$ counts used in the transfer are bounded above by the corresponding $E$ counts. Subtracting all the interclass missing counts gives \eqref{eq:k5-cross-linear}.

For the second bound, leave the $CF$ costs unchanged unless $X=Z=1$, but raise the $E'C_i$ costs in every case. When $XZ=0$, the original inequality \eqref{eq:k5-joint-local} is already sufficient. When $XZ=1$, the raised costs give $L'$, so the new conditional rule is valid in all cases. The extra conditional cost on the $CF$ pairs is
\[
 XZ\sum_{i,j}(\beta-h_i)\mathbf 1_{\{C_iF_j\text{ is missing}\}}
 \le4\alpha XZ\,
       \mathbf 1_{\{\text{some }C_iF_j\text{ is missing}\}},
\]
because $\beta-h_i=h_{3-i}\le\alpha$. The $E'C_i$ increase has already been bounded by the new $EC$ comparison; the unconditional $CF$ coefficient remains at most $993/1000$.

The row sums of $\alpha$ are one for each unordered $C$ source type pair, and the joint four-source law is independent of the auxiliary types. Thus, after summing with the same source weights and transferring, the extra conditional term is bounded by
\[
 4A_I\,\mathbb P(XZ=1,\ \text{some }C_iF_j\text{ is missing}),
\]
in the notation preceding Theorem~\ref{thm:k5-joint-charge}. Compare the four-source law with the product of its two pair marginal laws. As proved in Theorem~\ref{thm:k5-joint-interaction}, its Radon--Nikodym density has uniformly bounded $L^2$ norm, each pair marginal assigns probability $O(N^{-2})$ to a prescribed pair of labels, and the probability of any crossing conflict at a prime exceeding $Y=(\log N)/2$ is $O(\epsilon_N)$. On the event with no such conflict, the displayed probability is supported by exactly the mixed compatible quartets counted by $Q_I^{\mathrm{miss}}(G)$. Under the independent pair law that event has probability $O(Q_I^{\mathrm{miss}}(G)/N^4)$, and under the joint law its probability is therefore $O(\sqrt{Q_I^{\mathrm{miss}}(G)}/N^2)$ by Cauchy--Schwarz. Since $A_I=O(N^2)$, the extra conditional cost is $O(\sqrt{Q_I^{\mathrm{miss}}(G)}+N^2\epsilon_N)$. Subtraction of the interclass missing counts now gives \eqref{eq:k5-cross-quartets}. Dropping the even slot and every even interclass contribution gives the odd-label versions by the identical argument.
\end{proof}

\begin{corollary}[Saturation of the last canonical cut suffices]\label{cor:k5-last-cut-saturation}
Among $K_5$-free interval subgraphs for which $m_{CF}=o(N^2)$, the sharp limiting edge coefficient is
\[
 \frac{38623373}{13934592\pi^2},
\]
without any assumption on the missing edges in the first two prime cuts. The same coefficient is sharp if $Q_I^{\mathrm{miss}}(G)=o(N^4)$, without requiring $Q_I(G)=o(N^4)$. In either class, a sequence attaining the coefficient differs from the canonical cut by $o(N^2)$ edge edits. Correspondingly, the sharp coefficient for $K_4$-free subgraphs on the odd labels with $m_{CF}=o(N^2)$ is $10754189/(13934592\pi^2)$ in the full-interval normalization.

In particular, any sequence improving the candidate five-clique-free coefficient by a fixed positive amount must have both $m_{CF}\gg N^2$ and $Q_I^{\mathrm{miss}}(G)\gg N^4$.
\end{corollary}
\begin{proof}
Under the first hypothesis, \eqref{eq:k5-cross-linear} forces $\Delta\le o(N^2)$, and if $\Delta=o(N^2)$ it forces all the other missing interclass counts to be $o(N^2)$. Under the second hypothesis, \eqref{eq:k5-cross-quartets} gives the upper bound and forces all interclass missing counts to be $o(N^2)$ in the equality case. In either case the identity $\Delta=g_C+g_F-\sum_{A<B}m_{AB}$ gives $g_C+g_F=o(N^2)$ for an attaining sequence, which is precisely the required edit bound together with the missing counts. The canonical cut itself attains the coefficient and satisfies both conditions. The odd-label result follows from the corresponding odd-label inequality and canonical cut. Finally a fixed positive excess in \eqref{eq:k5-cross-linear} forces $m_{CF}\gg N^2$, and the same excess in \eqref{eq:k5-cross-quartets} forces $Q_I^{\mathrm{miss}}(G)\gg N^4$.
\end{proof}

The criterion with $Q_I^{\mathrm{miss}}$ is weaker than requiring sparse mixed compatible source quartets. For example, isolate $E,D$, retain every host edge between $C,F$, and choose bipartite subgraphs within each of $C,F$ with positive densities of mixed host-compatible pairs of edges. Such subgraphs exist by imposing two distinct compatible small-prime types in $C$, and using two disjoint parts of $F$ separated by occupation of the next prime, retaining the corresponding cross edges within these classes. Pairwise coprime quadruples of these four specified types have positive limiting density: the complete-period count for any fixed larger cutoff gives a positive compatible quadruple mass, and the conditional product of the tail compatibility probabilities converges to a positive number since $\sum_p p^{-2}<\infty$ (equivalently, apply the primewise clique coupling and the large-prime conflict estimate). The resulting graph is four-colorable, $Q_I(G)\gg N^4$, yet $Q_I^{\mathrm{miss}}(G)=0$. For the odd-label $K_4$-free problem, in contrast, every compatible pair of source edges must already have a missing crossing pair, so the two counts coincide. The last-cut criterion places no smallness condition on the two initial prime cuts; however it does not prove that arbitrary near-extremizers satisfy the last-cut hypothesis.

\subsection{A positive-density one-source stability theorem}

The source interaction estimate can be strengthened when one of the two source densities is small, even if the interclass missing-edge densities are unrestricted.

\begin{lemma}[High-moment source coupling]\label{lem:k5-source-moments}
With the sampling law and notation of Theorem~\ref{thm:k5-joint-interaction}, for arbitrary spanning subgraphs of the host,
\[
 \mathcal I_I(G)\le \frac98 A_I (xy)^{31/32}.
\]
\end{lemma}
\begin{proof}
Use the independent product of the separate pair marginals as reference measure. As in Theorem~\ref{thm:k5-joint-interaction}, the joint density $D$ is the product of the primewise densities of the union coordinates; conditional slot assignments and label choices have the same laws. At a prime $p>23$ let $a=2/(p+1)$. The $s$th moment of the density factor under the reference law is
\[
 M_s(p)=(1-a)^2\left(\frac{1-2a}{(1-a)^2}\right)^s
             +2a(1-a)^{1-s}.
\]
For $s=32$, let $M=\prod_{29\le p\le199}M_s(p)$ (products over primes). Each moment is at least one by Jensen's inequality. For $p>199$ the ratio in the first term is at most one, and the mean value theorem gives
\[
 M_s(p)\le 1+a^2+2(s-1)a^2(1-a)^{-s}
          \le 1+2sa^2(1-a)^{-s}.
\]
Here $a\le1/101$; writing $p=2k-1$ shows
$\sum_{p>199}a^2\le\sum_{k\ge101}k^{-2}\le1/100$.
It follows from $\log(1+z)\le z$ that
\[
 \|D\|_{32}\le M^{1/32}\exp(t),\qquad
 t=\frac2{100}\left(\frac{101}{100}\right)^{32}<1.
\]
The elementary finite rational inequality
\[
 M<\left(\frac98(1-t)\right)^{32}
\]
is checked by multiplying the displayed rational factors for primes $29$ through $199$ (the supplementary verifier performs this and the subsequent rational inequalities exactly). Since $\exp(t)\le(1-t)^{-1}$ for $0\le t<1$, we obtain $\|D\|_{32}\le9/8$ uniformly in the cutoff. Under the product law the event that both source edges are present has probability $xy$. H\"older's inequality with exponents $32$ and $32/31$ now gives the result.
\end{proof}

\begin{theorem}[Global stability with positive allowance on either source]\label{thm:k5-positive-source}
Put $m=\sum_{A<B}m_{AB}$ for the missing interclass edges of the canonical partition $E,D,C,F$ (omit $E$ in the odd-label problem). If
\[
 x\le\frac1{180}\qquad\text{or}\qquad y\le\frac1{240},
\]
then every spanning $K_5$-free interval subgraph, or $K_4$-free subgraph on the odd labels, satisfies
\begin{equation}\label{eq:k5-positive-source-edit}
  g_C+g_F\le \frac{993}{994}m+O(N^2\epsilon_N),
  \qquad
  e(G)-e(C_I^{(4)})\le-\frac{m}{994}+O(N^2\epsilon_N),
\end{equation}
where in the odd case the reference cut is its restriction to the odd labels. The same asymptotic conclusions hold for sequences satisfying either $g_C\le A_I/180+o(N^2)$ or $g_F\le B_I/240+o(N^2)$, allowing an $o(N^2)$ error in the displayed bounds.
Consequently the sharp limiting edge coefficients in these classes are respectively
\[
 \frac{38623373}{13934592\pi^2}
 \quad\text{and}\quad
 \frac{10754189}{13934592\pi^2},
\]
and every asymptotically attaining sequence in either class differs from its canonical cut by $o(N^2)$ edits. In particular any fixed positive asymptotic excess over the respective candidate requires both $g_C>A_I/180+o(N^2)$ and $g_F>B_I/240+o(N^2)$ in the sense that their normalized lower limits are strictly above the corresponding thresholds.
\end{theorem}
\begin{proof}
Write $R=A_I/B_I=(J_S-2u+u^2)/u^2$, where $u=\prod_{p\in S}(1-1/p)$ and $J_S=\prod_{p\in S}(1-p^{-2})$. Direct rational multiplication gives $0<R<3/4$. Set $\theta=31/32$ and $h=(1-\theta)^{1-\theta}\theta^\theta$. If either density is zero the interaction vanishes. Otherwise the weighted arithmetic--geometric mean inequality gives
\[
 Ax+By\ge (Ax)^{1-\theta}(By)^\theta/h,
 \qquad
 Ax+By\ge (Ax)^\theta(By)^{1-\theta}/h
\]
for $A=A_I$, $B=B_I$. Lemma~\ref{lem:k5-source-moments} therefore yields the two simultaneous estimates
\[
 \frac{\mathcal I_I(G)}{Ax+By}
 \le \frac98 R^\theta h x^{15/16},\qquad
 \frac{\mathcal I_I(G)}{Ax+By}
 \le \frac98 R^{1-\theta}h y^{15/16}.
\]
For $x\le1/180$ the first is strictly below $6/1000$, and for $y\le1/240$ the second is strictly below $6/1000$: after taking the 32nd powers it suffices to check
\[
 \left(\frac98\right)^{32}
 \left(\frac34\right)^{31}\frac1{32}
 \left(\frac{31}{32}\right)^{31}180^{-30}
 <\left(\frac6{1000}\right)^{32},
 \qquad
 \left(\frac98\right)^{32}\frac1{32}
 \left(\frac{31}{32}\right)^{31}240^{-30}
 <\left(\frac6{1000}\right)^{32}.
\]
The second check uses just $R^{1-\theta}<1$. The strict slack also permits a vanishing additive enlargement of either density threshold. By the marginal identities, $Ax+By=g_C+g_F+O(P_YN)$. Insert the interaction estimate in Theorem~\ref{thm:k5-joint-charge}, using $P_YN=O(N^2\epsilon_N)$ and bounding every missing-edge coefficient by $993/1000$. Rearrangement proves the first inequality in \eqref{eq:k5-positive-source-edit}; subtraction of $m$ proves the second, since no host edges occur within $E,D$. The canonical cut attains the coefficient in each case. For an attaining sequence the deficit bound forces $m=o(N^2)$ and the marginal identity for edge excess then gives $g_C+g_F=o(N^2)$. Both arguments apply with the even contributions omitted. Finally $A_I/N^2$ and $B_I/N^2$ tend to strictly positive constants; the strict slack in the two rational inequalities gives the claimed necessary lower limits for fixed positive excess.
\end{proof}

This improves the asymptotically absent-source criterion of Corollary~\ref{cor:k5-two-source-obstruction}: a source may now contain a fixed positive quadratic number of edges. Neither the smallness of any particular missing cross cut nor the saturation of the first two prime cuts is needed. The next criterion covers some cases in which both source densities exceed these thresholds.

\subsection{Source degrees at missing residual pairs}

The interaction can be localized to the endpoints of missing $CF$ edges. Conditioning on these endpoints leaves just two random source slots. Their correlation bound is smaller than that for two random pairs, and the relevant degree product is averaged only over the missing cut.

Let $\mathcal M$ be the set of missing host edges $cf$ with $c\in C$, $f\in F$. Write $s$ for the small type of $c$. For $t\ne\varnothing$ disjoint from $s$, define
\[
 b_{st}=\frac{2w_t}{u}\sum_{\text{rows on }\{s,t\}} h_{i(t)},
 \qquad b_s=\sum_t b_{st},
\]
where $i(t)$ is the slot carrying $t$ in the ordered row of Theorem~\ref{thm:k5-joint-charge}. In particular the weight uses the slot opposite $c$. Empty sums are zero.

For each $cf\in\mathcal M$, prescribe a new label in $C$ of type $t$ or in $F$ of empty type. For its tail, exclude primes $23<p\le Y$ dividing $cf$ and independently include each remaining tail prime with probability $1/(p-1)$. Choose uniformly in the resulting full type. Let $d_t(c;f)$ be the probability that a new $C$ label so chosen is adjacent to $c$ in $G$, and $d_F(f;c)$ the corresponding probability of adjacency to $f$ for a new $F$ label. Put
\[
 d_C(c;f)=\frac{1}{b_s}\sum_t b_{st}d_t(c;f)
 \quad(b_s>0),\qquad
 v_{cf}=d_C(c;f)d_F(f;c),
\]
taking $d_C=0$ when $b_s=0$. Let $v$ be the mean of $v_{cf}$ over $\mathcal M$, or zero for an empty cut of missing pairs.

\begin{theorem}[Stability from mean endpoint degrees]\label{thm:k5-rooted-mean}
In both settings of Theorem~\ref{thm:k5-positive-source}, let $\Delta$ denote the edge count minus that of the corresponding canonical cut. Uniformly in the interval start,
\begin{equation}\label{eq:k5-rooted-mean}
 \Delta\le -\frac7{1000}m+
 \frac{1457}{1000}m_{CF}\left(v+\frac{\sqrt v}{27}\right)
 +O(N^2\epsilon_N).
\end{equation}
If $v\le1/400$, then
\[
 \Delta\le -m/2000+O(N^2\epsilon_N).
\]
The same conclusion holds for $v\le1/400+o(1)$ for sufficiently large $N$. In particular the sharp coefficients and edit stability of Theorem~\ref{thm:k5-positive-source} hold under this mean condition, without individual bounds on $x$ or $y$.
\end{theorem}
\begin{proof}
Use the conditional cost rule in the proof of Theorem~\ref{thm:k5-residual-cross-saturation}. The unconditional costs, including the raised even costs, have ratios at most $993/1000$. For a missing $C_iF_j$ the extra cost is precisely $h_{3-i}XZ$. For fixed $s,t$, summing over both possible $j$ and the auxiliary rows and dividing by the ordinary $CF$ capacity $uw_s$ gives $b_{st}$, since each row has mass $w_sw_t$. In particular
\[
 b_s\le 1457/1000.
\]
Indeed, in the integer notation of Theorem~\ref{thm:k5-joint-charge}, sum $W_t(2D_0 h_{i(t)})$ over these rows and compare with $1457D_0U/1000$ for each $s$. The accompanying verifier \texttt{verify\_k5\_rooted.py} performs all these integer comparisons.

Given the two labels $c,f$ in these slots, any prime already used by them is unavailable. At each other tail prime the two remaining source indicators are mutually exclusive with common marginal
\[
 q_p=\frac{1/(p+1)}{1-2/(p+1)}=\frac1{p-1}.
\]
This follows by conditioning the four-slot marginal, since choosing labels within their types gives no further information about the other slots. The coordinates remain independent across primes. The conditional transition on one coordinate has nonconstant eigenvalue $-q_p/(1-q_p)=-1/(p-2)$. By the tensor product argument of Theorem~\ref{thm:k5-joint-interaction}, the absolute centered correlation is at most $1/27$, also when no random prime remains, in which case the covariance vanishes. Independent label choices within types cannot increase this bound. Thus for a fixed opposite type $t$,
\[
 \mathbb E[XZ\mid c,f,t]\le
 d_t(c;f)d_F(f;c)+\frac1{27}\sqrt{d_t(c;f)d_F(f;c)}.
\]
Averaging with weights $b_{st}/b_s$ and using concavity bounds this by $v_{cf}+\sqrt{v_{cf}}/27$ after averaging.

For clarity, the rooted pair marginal at fixed $s$ is the ordinary product law conditioned on tail compatibility, independently of $t$ and the auxiliary row. Its mass at each compatible pair of labels is
$9(1+O(P_Y/N))/(N^2J_{23,Y}w_su)$
by uniform full-type counting. Multiplication by the row scale $N^2J_{23,Y}/9$ therefore gives exactly the above capacity normalization up to $O(P_YN)$ in total. Truncated pairs outside the true host contribute $O(N^2\epsilon_N)$ by the large-prime estimate and the uniform coefficient bound. Subtracting $m$ and applying concavity again over $\mathcal M$ proves \eqref{eq:k5-rooted-mean}. Finally
\[
 \frac{1457}{1000}\left(\frac1{400}+\frac1{540}\right)<\frac{13}{2000}.
\]
The strict margin permits the stated perturbation. The canonical cut has $v=0$, and attainment forces $m=o(N^2)$, hence also $g_C+g_F=o(N^2)$ by the edge identity.
\end{proof}

\begin{corollary}[Concentration necessary for excess]\label{cor:k5-rooted-excess}
If $\Delta\ge\delta N^2$ for fixed $\delta>0$, then $\gg_\delta N^2$ missing $CF$ pairs satisfy $v_{cf}>1/400$.
\end{corollary}
\begin{proof}
Before averaging over $\mathcal M$, each pair below or at the threshold absorbs less than $13/2000$ of the available $7/1000$ slack. Each remaining pair contributes at most $1457/1000$ in extra cost by bounding $XZ$ by one. Thus if $H$ counts the latter pairs, then
$\Delta\le -m/2000+(1457/1000)H+O(N^2\epsilon_N)$.
\end{proof}

To see the distinction from a global one-source bound, divide $I$ into twenty consecutive blocks of sizes differing by at most one and match them in ten pairs. Keep all canonical cross edges except those between $C$ and $F$, deleting that entire cut. Within each of $C,F$ keep precisely the host edges joining matched blocks. A clique meets at most one residual class and takes at most two vertices there, so the required clique exclusions hold. Each full type has proportion $1/20+O(P_Y/N)$ in any prescribed block by periodicity. Hence each conditional degree is at most $1/20+O(P_Y/N)$ and $v\le1/400+o(1)$. Under either source marginal the two labels land in matched blocks with probability $1/20+O(P_Y/N)$, and conflicts above $Y$ cost $O(\epsilon_N)$. Thus $x,y\to1/20$, both beyond the respective allowances in Theorem~\ref{thm:k5-positive-source}.

\subsection{Splitting the interaction between two missing cuts}

The extra cost on a missing $C_iF_j$ in Theorem~\ref{thm:k5-rooted-mean} can be reduced to $\alpha/2$ if a second cost is allowed on missing $DC_i$ pairs. This gives a separate test on each cut. In particular, the second test is vacuous when the $DC$ cut is complete.

\begin{lemma}[Split local charge]\label{lem:k5-split-local}
Use the slots and weights of \eqref{eq:k5-joint-local-weights}. Start with costs $h_i$ on $C_iF_j$, $\alpha$ on $DC_i$, and $\beta$ on all other interclass pairs. When $XZ=1$, increase the first two costs respectively by
\[
 \alpha/2,\qquad h_i-\alpha/2.
\]
Then the sum of the costs of missing interclass pairs is at least $\alpha X+\beta Z$ in both slot systems.
\end{lemma}
\begin{proof}
For $XZ=0$ this follows from \eqref{eq:k5-joint-local}, since the even costs have only increased. Otherwise every missing pair costs at least $\alpha$, and no single vertex meets all missing pairs, since deleting it would leave a forbidden clique. Three or more missing pairs therefore suffice by $\beta\le2\alpha$. If there are exactly two they are disjoint. A pair costing $\beta$ suffices together with the other pair. In the remaining case the two pairs must use distinct $C$ slots, each costing $h_i+\alpha/2$, giving $\beta+\alpha$ in total.
\end{proof}

For $cf\in\mathcal M$ with $c$ of type $s$, replace the weights $b_{st}$ in the preceding subsection by
\[
 a_{st}=w_t/u\qquad(t\ne\varnothing,\ t\cap s=\varnothing).
\]
Write $v_1$ for the resulting mean of degree products, with the same zero conventions. For a missing host pair $dc$ between $D$ and $C$, of types $z,s$ respectively, put
\[
 k_{szt}=\frac{2w_t}{w_z}
 \sum_{\text{rows on }\{s,t\}\text{ with auxiliary type }z}
 (h_{i(s)}-\alpha/2).
\]
Condition the source slots on the two labels $d,c$. For each tail prime dividing $dc$ leave all three remaining source slots empty at that prime. At every other tail prime independently assign it to at most one of these slots, with probability $1/(p-1)$ for each slot and the remaining probability for none. The slots are one $C$ label of type $t$ and two $F$ labels of empty small type. Choose labels independently within full types. Let $r_t$ be the probability that the new $C$ label is adjacent to $c$, and $q$ the probability that the two $F$ labels form an edge. These probabilities depend on $dc$, and $q$ is independent of $t$. Define
\[
 v_2=\frac1{m_{DC}}\sum_{dc\ \mathrm{missing}}
 q\,\frac{\sum_t k_{szt}r_t}{\sum_t k_{szt}},
\]
with zero for a zero denominator at either stage. Both means use marginal probabilities, so their evaluation requires no joint source-edge count.

\begin{theorem}[Two conditional tests for stability]\label{thm:k5-split}
With $m,\Delta$ as in Theorem~\ref{thm:k5-rooted-mean}, in both the full and odd-label problems,
\begin{align*}
 \Delta\le {}&-\frac7{1000}m+
 \frac{950}{1000}m_{CF}\left(v_1+\frac{\sqrt{v_1}}{27}\right)\\
 &+\frac{497}{1000}m_{DC}\left(v_2+\frac{\sqrt{v_2}}{18}\right)
 +O(N^2\epsilon_N).
\end{align*}
In particular, if $v_1\le1/225$ and $v_2\le1/121$, then
\[
 \Delta\le-\frac3{10000}m+O(N^2\epsilon_N).
\]
The same conclusion holds with vanishing additive relaxations of both thresholds. The sharp coefficients and edit stability of Theorem~\ref{thm:k5-positive-source} follow in these classes.
\end{theorem}
\begin{proof}
Sum Lemma~\ref{lem:k5-split-local} over the rows of Theorem~\ref{thm:k5-joint-charge}. The unconditional costs are those of the conditional rule in Theorem~\ref{thm:k5-residual-cross-saturation} before applying its $XZ$ increment, so their ratios are at most $993/1000$. At a fixed $CF$ pair, the two possible $F$ slots give total extra weight $\alpha$ before multiplication by $XZ$. The row sum of $\alpha$ for fixed $s,t$ is one, so division of $w_sw_t$ by $uw_s$ gives $a_{st}$. At a fixed $DC$ pair the capacity is $w_sw_z/2$, giving exactly $k_{szt}$ after summation. The exact maxima are
\[
 \max_s\sum_t a_{st}=\frac{157435}{165888}<\frac{950}{1000},
 \qquad
 \max_{s,z}\sum_t k_{szt}=\frac{1116574849}{2250000000}<\frac{497}{1000}.
\]
For the first, maximize $(D_s-u)/u$ at $s=\{23\}$. For the second, in the integer notation of the joint certificate, add $W_t(r_{10}+r_{11})$ when $s$ is first and $W_t(r_{01}+r_{11})$ when $s$ is second, then divide by $D_0W_z$. The verifier \texttt{verify\_k5\_split.py} checks both maxima and all four extreme weight profiles of the local rule.

The $CF$ conditional estimate follows as in Theorem~\ref{thm:k5-rooted-mean} with the new weights. For $DC$, the prescribed slots exclude two of the original options at every unused prime, giving the stated three-slot law. The remaining $C$ indicator and the union indicator of the two $F$ slots are mutually exclusive with probabilities $a=1/(p-1)$ and $b=2/(p-1)$. Their absolute correlation is
\[
 \sqrt{\frac{ab}{(1-a)(1-b)}}=
 \sqrt{\frac{2}{(p-2)(p-3)}}\le\sqrt{\frac{2}{27\cdot26}}<\frac1{18}.
\]
Indeed the covariance is $-ab$. In the normalized bases consisting of the constant and the standardized centered indicator on each side, the conditional expectation matrix is diagonal with entries one and the signed correlation. Tensor products thus give norm at most $1/18$ on centered functions. Conditional on the union, assignments to the $F$ slots are uniform and independent of the remaining $C$ coordinates. Consequently the joint probability is at most $r_tq+\sqrt{r_tq}/18$ by the variance bound for indicators. Concavity first over types and then over missing pairs yields the two displayed mean terms. The pair-law transfer is identical for the two cuts, using small-type masses $w_sw_z/18$ for $DC$ and $w_su/9$ for $CF$. The bounded total increments allow the same $O(P_YN+N^2\epsilon_N)$ error for type counting and deletion of large-prime conflicts.

Finally both $(950/1000)(1/225+1/405)$ and $(497/1000)(1/121+1/198)$ are strictly less than $67/10000$. Since $m_{CF}+m_{DC}\le m$, this gives the claimed slack, including under vanishing perturbations. The canonical cut satisfies both tests, and the deficit again forces $o(N^2)$ edits at attainment.
\end{proof}

\begin{corollary}[Two alternatives for positive excess]\label{cor:k5-split}
If $\Delta\ge\delta N^2$ with fixed $\delta>0$, then either $\gg_\delta N^2$ missing $CF$ pairs have individual product above $1/225$ in the first mean, or $\gg_\delta N^2$ missing $DC$ pairs have individual product above $1/121$ in the second.
\end{corollary}
\begin{proof}
Apply the two estimates before averaging over pairs. With $H_1,H_2$ counting the respective exceptional pairs, bound $XZ$ by one there. This gives
\[
 \Delta\le-3m/10000+(950H_1+497H_2)/1000+O(N^2\epsilon_N),
\]
which proves the alternative.
\end{proof}

For example, use the matched-block construction after Corollary~\ref{cor:k5-rooted-excess} with sixteen blocks, and delete the entire $DC$ cut as well. Then $x,y\to1/16$. Each new $C$ label has probability at most $1/16+O(P_Y/N)$ of lying in the block matched to the fixed $C$ label. The analogous bound holds for a new $F$ label relative to a fixed one, and also for the two new $F$ labels by conditioning on their full types. Thus both means are at most $1/256+o(1)$ even with both tested cuts entirely missing. The two tests use different weights from the earlier single test, so they are alternative sufficient conditions.

\subsection{A signed count of the missing interclass pairs}

The two exceptional sets of Corollary~\ref{cor:k5-split} can both be large in a graph with a quadratic deficit. To distinguish such graphs from candidates for positive excess, we retain the entire set of missing interclass pairs in each sample.

Use the rows of Theorem~\ref{thm:k5-joint-charge}, choosing a row with probability $w_sw_t\alpha/T$. This is a probability law by the row sums. Choose the auxiliary even type when present and all labels as in that theorem. Let $M$ consist of all missing interclass slot pairs, $R$ the number of its $CF$ pairs, and $J$ the event $|M|=R=1$. In the following table write $a=\alpha$, $b=\beta$, and $i'=3-i$. Assign a score $P$ from the table, with value zero in every unlisted case. Each description specifies the entire set $M$. In the first two rows the two pairs must be disjoint. The symbol $B$ denotes any interclass pair other than a $CF$ or $DC$ pair.
\[
\begin{array}{c|l|c}
 |M|&\text{missing pairs}&aP\\\hline
 2& C_iF_j,\ C_{i'}F_{3-j}&a\\
 2& C_iF_j,\ DC_{i'}&h_{i'}\\
 2& C_iF_j,\ B\ \text{disjoint from }C_iF_j&a-h_i\\
 3& C_iF_1,\ C_iF_2,\ C_{i'}F_j&a-h_i\\
 3& C_iF_1,\ C_iF_2,\ DC_{i'}&(h_{i'}-h_i)_+
\end{array}
\]
In particular $0\le P\le1$. The score uses no information about the two internal edges.

\begin{lemma}[Exact positive part of the local deficit]\label{lem:k5-signed-pattern}
Let $L$ charge $h_i$ on each missing $C_iF_j$, $a$ on each missing $DC_i$, and $b$ on every other missing interclass pair. In both slot systems,
\[
 (aX+bZ-L)_+=aXZP,\qquad
 aX+bZ-L\le aXZP-\tfrac12a\mathbf1_J .
\]
\end{lemma}
\begin{proof}
When $XZ=0$ the original local inequality \eqref{eq:k5-joint-local} suffices, since the even costs have only increased. On $J$ both source edges must be absent: if either is present, discard the endpoint of the unique missing pair in the other source class to obtain a forbidden clique. Thus the loss on $J$ is at least $a/2$.

Suppose $XZ=1$. No vertex meets all missing pairs, so there are at least two, disjoint if exactly two. Two non-$CF$ pairs suffice to pay $a+b$ unless both are $DC$ pairs. In that case a third missing pair is necessary, and even the cheapest $CF$ pair costs at least $b-a$ since $h_{i'}\le a$. With no non-$CF$ pairs, two disjoint pairs cost $b$, three cost $b+h_i$ for the repeated index, and four cost $2b$.

It remains to consider exactly one non-$CF$ pair. With one $CF$ pair, disjointness gives the second and third rows. With at least two $CF$ pairs, a non-$CF$ cost of $b$ suffices since each $CF$ cost is at least $a/2$. For a non-$CF$ cost of $a$, two different $C$ indices among the $CF$ pairs already give $b$. Otherwise both $CF$ pairs meet $C_i$ and the $DC$ pair must meet $C_{i'}$. Subtracting $a+2h_i$ from $a+b$ gives the final row. These cases prove the identities. The accompanying verifier \texttt{verify\_k5\_patterns.py} independently checks the table on both finite slot systems.
\end{proof}

\begin{theorem}[Stability from interclass patterns]\label{thm:k5-signed-pattern}
In both settings of Theorem~\ref{thm:k5-split},
\begin{equation}\label{eq:k5-signed-pattern}
 \Delta\le -\frac7{1000}m+
 A_I\left(\mathbb E[XZP]-\frac12\mathbb P(J)\right)
 +O(N^2\epsilon_N).
\end{equation}
In particular the condition
\[
 \mathbb E P\le\frac12\mathbb P(J)+\frac3{1000}\mathbb E R
\]
on the interclass graph alone implies
\[
 \Delta\le-\frac{13}{10000}m+O(N^2\epsilon_N).
\]
Allowing an additive $O(\epsilon_N)$ in the condition, the sharp coefficients and edit stability of Theorem~\ref{thm:k5-positive-source} hold in this class.
\end{theorem}
\begin{proof}
Multiply the local inequality by $N^2J_{23,Y}w_sw_t/9$ and sum over rows after conditional expectation. The source terms dominate $g_C+g_F$ up to the transfer error by the two source normalizations. The costs in $L$ have the unconditional ratios of the proof of Theorem~\ref{thm:k5-split}, at most $993/1000$. The remaining signed terms carry precisely the law above with factor $A_I$, proving \eqref{eq:k5-signed-pattern}. To estimate $A_I\mathbb E R$, charge $a$ on every missing $CF$ pair. For fixed type $s$ the capacity ratio is $2\sum_t w_t/u$ over disjoint nonempty $t$, by the two $F$ slots and the row sums. This is at most $19/10$ by Theorem~\ref{thm:k5-split}. Hence
\[
 A_I\mathbb E R\le\tfrac{19}{10}m_{CF}+O(N^2\epsilon_N).
\]
Here and above the errors include truncated compatible pairs lost at primes above $Y$. Now use $XZP\le P$ and $7/1000-(3/1000)(19/10)=13/10000$. For the canonical cut only large-prime conflicts produce missing pairs in the sample, so $\mathbb E P=O(\epsilon_N)$. Allowing an additive $O(\epsilon_N)$ in the condition preserves the displayed bound and includes this cut. Attainment then forces $m=o(N^2)$ and hence $g_C+g_F=o(N^2)$.
\end{proof}

\begin{corollary}[Sparse missing patterns necessary for excess]\label{cor:k5-signed-pattern}
For fixed $\delta>0$, if $\Delta\ge\delta N^2$ then
\[
 \mathbb P(XZ=1,\ P>0)\ge
 \tfrac12\mathbb P(J)+\frac{7m}{1000A_I}+\frac{\delta N^2}{2A_I}
\]
for sufficiently large $N$. In particular a positive proportion of samples contain both source edges and exactly two or three missing interclass pairs in the listed configurations.
\end{corollary}
\begin{proof}
Use $XZP\le\mathbf1_{\{XZ=1,\ P>0\}}$ in \eqref{eq:k5-signed-pattern} and absorb the error into $\delta N^2/2$.
\end{proof}

Both exceptional sets in Corollary~\ref{cor:k5-split} can be quadratic while the score vanishes identically. Use two matched blocks in the construction following that corollary, deleting both the entire $CF$ and the entire $DC$ cut. Every sample has $R=4$. To verify the exceptional sets, fix $s,z$ for which $\sum_t k_{szt}>0$, available by the positive maximum in Theorem~\ref{thm:k5-split}. For the $CF$ test take roots of type $s$ on the $C$ side, and for the $DC$ test use roots of types $z,s$. Both families of missing host pairs have order $N^2$ by compatibility and the pair counts. Before testing primes above $Y$, each adjacency probability in the two products is $1/2+O(P_Y/N)$ by uniform block counts in every full type. Averaged over either family of roots, the loss from larger primes is $O(\epsilon_N)$: under the truncated root law each tested pair has the compatible tail marginal, and restricting to true host roots changes the average of a bounded variable by $O(\epsilon_N)$. There are only finitely many fixed small types. Thus on all but $o(N^2)$ roots in either family both factors exceed $1/3$, proving the assertion. The signed bound gives a linear deficit even though both exceptional sets are large.

\subsection{Overlapping samples with a common source pair}

Keep the row, the auxiliary types and the labels of $C_1,C_2,D$ and, when present, $E'$ fixed across several tests. Call these $r$ slots the core, with $r=3$ or $4$. Write $d$ for the number of missing interclass pairs inside the core, excluding the source pair $C_1C_2$. We first bound the average local deficit in a finite graph. In this argument $L$ has the costs of Lemma~\ref{lem:k5-signed-pattern}.

\begin{lemma}[Shared core with twenty-six additional slots]\label{lem:k5-shared}
Let a $K_{r+1}$-free graph consist of the core and $26$ further slots of class $F$. For each unordered pair of further slots take its induced sample with the core. The mean of
\[
 (aX+bZ-L)/a
\]
over the $325$ pairs is at most $13/25$, sharply for both values of $r$. It is nonpositive if $d\ge2$. More precisely, for $a=2$ the following upper bounds on the mean are given in units of $1/650$, with $h_1,h_2$ interchangeable:
\[
\begin{array}{c|rrr}
(h_1,h_2)&d=0&\text{one missing }DC_i&\text{one other missing core pair}\\\hline
(1,1)&338&91&121\\
(1,2)&234&234&0\\
(2,2)&26&182&0
\end{array}
\]
For general weights interpolate by any convex decomposition of $(h_1/a,h_2/a)$ into the four corners of $[1/2,1]^2$.
\end{lemma}
\begin{proof}
The case $d\ge2$ follows from the pattern table, and $X=0$ gives a nonpositive mean. Suppose $X=1$. Let $L_0$ be the fixed cost of missing core pairs, and let $w(v)$ be the combined cost of missing pairs from $v\in F$ to the core. The sum of the unnormalized deficits is
\[
 325(a-L_0)+b e(F)-25\sum_{v\in F}w(v).
\]
For fixed core maximize this expression, breaking ties by maximizing the sum of squares of the sizes of the classes of $F$ vertices with identical open neighborhoods in the whole graph. Two nonadjacent $F$ vertices must have equal values of $b\deg_F(v)-25w(v)$, since replacing one by a copy of the other preserves clique exclusion. If they lie in different classes, the two classes are mutually nonadjacent. Copying one entire class onto the other (giving all vertices of one class the neighborhood of a representative of the other) preserves the objective and merges them without splitting another class. This contradicts the tie break. Thus $F$ is complete multipartite with at most $r$ parts and a common core neighborhood within each part.

Choose a clique in the core of size $r$ if $d=0$, and of size $r-1$ otherwise, deleting the $C$ endpoint for a missing $DC$ pair. For any $j$ parts, their representatives form a clique, so at least $j-d$ vertices of the chosen clique are missed by their combined lists of nonneighbors. Otherwise the common neighbors there extend them to a forbidden clique. Adjoining $d$ dummy vertices of zero cost available to every part, Hall's theorem assigns distinct missed vertices or dummies to the parts. Each assigned cost is at most the corresponding $w(v)$. Thus the possible costs are bounded below by using distinct entries of the following lists, where $h\le k$ are the ordered $h_i$:
\[
 (h,k,b,b),\qquad (0,h,b,b),\qquad (0,h,k,b)
\]
in the three respective columns. Indeed a missed auxiliary vertex costs $b$, and for the middle column at most one $C$ vertex remains. For the last column retaining both cheap entries only relaxes the bound. Lists for $r=3$ are padded with an extra entry.

For a list $u$ take the maximum over nonnegative integer quadruples $n$ with sum $26$ of
\[
 325(a-L_0)+\frac b2\left(26^2-\sum_i n_i^2\right)-25\sum_i u_i n_i .
\]
Here $L_0=0,a,b$ respectively. Including zero parts permits unused entries. Enumerating $n_1=0,\ldots,26$, then $n_2=0,\ldots,26-n_1$, then $n_3=0,\ldots,26-n_1-n_2$ and setting $n_4$ to the remainder gives the table, replacing negative maxima by zero to allow $X=0$. The last column before replacement is $121,-91,-408$. The supplied \texttt{verify\_k5\_shared.py} checks the enumeration. The normalized expression for any fixed graph is affine in the two normalized weights, proving interpolation.

For sharpness take a complete core, weights $a=b=2$, $h_1=h_2=1$, and two independent groups of thirteen further slots with all edges between groups. Group $i$ misses exactly $C_i$ in the core. A clique using one or two groups loses at least that many core vertices. Precisely the $169$ cross-group pairs have normalized deficit one and the others have deficit zero. Thus the mean is $169/325=13/25$.
\end{proof}

Let $\mathcal K$ record the row, auxiliary types and core labels under the law of Theorem~\ref{thm:k5-signed-pattern}. Let $U$ mean that some label of $F$ in the interval is adjacent to every core vertex. Define $B(\mathcal K)=0$ when $d\ge2$ or when $d=0$ and $U$ holds. Otherwise take the interpolated bound in Lemma~\ref{lem:k5-shared}, for example using the four row coefficients $r_{ij}/\sum r_{ij}$ in the joint certificate. Put
\[
 W=\min\{\mathbb E[P\mid\mathcal K],B(\mathcal K)\}.
\]
Neither $U$ nor $W$ needs the internal edges of the residual classes.

\begin{theorem}[Stability from shared cores]\label{thm:k5-shared}
In both interval problems,
\[
 \Delta\le-\frac7{1000}m+
 A_I\left(\mathbb E W-\tfrac12\mathbb P(J)\right)+O(N^2\epsilon_N).
\]
Consequently the condition
\[
 \mathbb E W\le\tfrac12\mathbb P(J)+\tfrac3{1000}\mathbb E R+O(\epsilon_N)
\]
implies $\Delta\le-13m/10000+O(N^2\epsilon_N)$, with the sharp coefficients and edit stability of Theorem~\ref{thm:k5-positive-source}.
\end{theorem}
\begin{proof}
Use Lemma~\ref{lem:primewise-clique-coupling} with $r+26\le30$ slots, permissible since the first tail prime is $29$. All further slots have empty small type. The primewise assignment restricted to the core and any two further slots is exactly the original sample law, because forgetting slots simply adds their probabilities to the unused option. Independent uniform choices within full types preserve this property even conditional on $\mathcal K$. Repeated labels cause no problem: give the slots the adjacency of their labels, so any clique has distinct labels.

If $d=0$ and $U$ holds, then $X=0$ by clique exclusion, hence the conditional mean normalized deficit is at most $-\mathbb P(J\mid\mathcal K)/2$ by Lemma~\ref{lem:k5-signed-pattern}. In all other cases $J$ is impossible: either a core pair is missing or each further slot misses a core vertex. The conditional mean is then bounded by both $\mathbb E[P\mid\mathcal K]$ and the shared-core bound, the latter by averaging over all pairs in the enlarged sample. Taking expectations and using the same unconditional costs and estimate for $A_I\mathbb E R$ as in Theorem~\ref{thm:k5-signed-pattern} proves the assertions. The canonical cut qualifies since $\mathbb E W\le\mathbb E P$.
\end{proof}

The new test strictly enlarges the interclass criterion. Split $C$ by position into the two halves of $I$, and split $F$ by position into three consecutive portions of relative lengths $0.49,0.49,0.02$ of $I$, rounding endpoints. From the canonical cut delete all edges from half $i$ of $C$ to portion $i$ of $F$ for $i=1,2$. This remains a subgraph of the cut. Every prescribed full type has the indicated proportions up to $O(P_Y/N)$. With probability $1-O(\epsilon_N)$ the core has $d=0$ and admits a common neighbor in the third portion: indeed, a sampled further slot falls there with conditional probability $0.02+O(P_Y/N)$, and the unconditional probability of a large-prime conflict with the core is $O(\epsilon_N)$. Thus $\mathbb E W=O(\epsilon_N)$. In contrast, opposite $C$ halves and opposite first two $F$ portions give two disjoint missing pairs except for large-prime conflicts, so $\mathbb E P\ge0.49^2-o(1)$. A singleton missing pair requires a slot in the third portion or a large-prime conflict, giving $\mathbb P(J)\le0.04+o(1)$. Since $R\le4$, the earlier pattern test fails. This separates the two tests without asserting sharpness of the finite mean bound for interval graphs.

\subsection{Simultaneous extremizers and a stricter interval bound}

Consider several cores sharing the same set of $26$ further slots. For the finite statement the slots are vertices of a common graph. The two $C$ vertices of each core form an edge of a graph $H$ on the $C$ vertices, counted with multiplicity if a pair is used more than once. Assume $H$ is nonempty. Write $\tau$ for the minimum fraction of edges of $H$ left uncut by a bipartition.

\begin{theorem}[Rigidity on common slots]\label{thm:k5-common-rigidity}
Suppose every core is complete and $h_1=h_2=a/2$ in each sample. Assume clique exclusion as in Lemma~\ref{lem:k5-shared} on each core with the common further slots. Then the mean normalized deficit, averaged uniformly over cores and unordered pairs of further slots, is at most
\[
 \frac{13}{25}(1-\tau^2).
\]
Simultaneous attainment of $13/25$ requires a common $K_{13,13}$ on the further slots. For each core, the two sides miss precisely the two respective $C$ vertices in that core, up to interchange. In particular $H$ is bipartite. Every bipartite $H$ without loops admits such a realization.
\end{theorem}
\begin{proof}
Scale to $a=b=2$. For one core each further vertex misses at least one core vertex. Let $x,y$ count those missing precisely the first or the second $C$ vertex, respectively, and $m_*=26-x-y$ count the rest. The first two groups are each independent, since two adjacent vertices of one group together with their $r-1$ common core neighbors would violate clique exclusion. All remaining vertices cost at least two instead of one. If $D_*$ denotes the mean normalized deficit for this core, then
\[
 650 D_*\le 2\left(xy+m_*(26-m_*)+\binom{m_*}{2}\right)-25m_*
 =338-\frac{(x-y)^2+m_*^2}{2}.
\]
For each further vertex, partition the vertices of $H$ by adjacency to it. Every uncut edge counts that further vertex among the remaining vertices of its core. Thus the average $m_*$ is at least $26\tau$. Jensen's inequality gives the assertion since $26^2/1300=13/25$.

Equality at $13/25$ forces $m_*=0$, $x=y=13$ and all edges between the two groups. The bipartition of the connected graph $K_{13,13}$ is unique up to interchange, so the groups agree across cores. Conversely, give the vertices of $H$ a proper two-coloring, give each further group all neighbors of the opposite color in $H$ and none of its own color, and join the two groups completely. Adjoin a common clique of $r-2$ auxiliary vertices adjacent to all other vertices. Outside this clique the graph is bipartite, so clique exclusion holds globally. Each edge of $H$ with the auxiliaries now gives the equality construction.
\end{proof}

The interval law imposes another restriction even for one core. The following estimate uses the separate prime coordinates rather than only the number of further slots.

\begin{lemma}[Conditional probability of two visits to a set]\label{lem:k5-two-visits}
Condition on $\mathcal K$ as in Theorem~\ref{thm:k5-shared}. For a set of $F$ labels of conditional marginal probability $s$, the probability that both further slots belong to the set is at least
\[
 Q(s)=(1+\lambda)s^2-\lambda s-H_0\max\{s^2,(1-s)^2\},
 \qquad \lambda=1/1999,
\]
where
\[
 H_0=\sum_{29\le p<2003}\frac{1/(p-4)-\lambda}{p-4}<\frac{9581}{10^6}
\]
and the sum is over primes.
\end{lemma}
\begin{proof}
At an unused tail prime the two slots have mutually exclusive indicators with common probability $q=1/(p+1-r)$, by conditioning away the $r$ core choices. Primes used by the core are deterministic. The conditional expectation operator at an unused prime has nonconstant eigenvalue $-q/(1-q)=-1/(p-r)$, and the primes are independent. Let $f$ be the conditional probability of membership given the tail type of a single slot. The desired probability equals the inner product of $f$ with its image under the product operator, since the label choices are independent within types. The constant term contributes $s^2$, and the sum of squared nonconstant coefficients in the orthonormal product basis is at most $s(1-s)$.

Every negative eigenvalue involving at least three coordinates has modulus at most $1/(25\cdot27\cdot33)<\lambda$. Only singleton coordinates below $2003$ can require a correction to the lower bound $-\lambda$. For one such coordinate let $s_1,s_0$ denote the membership probabilities conditional on occupation and nonoccupation. Its squared coefficient is
\[
 q(1-q)(s_1-s_0)^2=\frac{q}{1-q}(s_1-s)^2
 \le\frac{\max\{s^2,(1-s)^2\}}{p-4}.
\]
Summing the corrections gives the claim, also when some of the displayed primes are unavailable.
\end{proof}

\begin{theorem}[Interval refinement of the shared-core bound]\label{thm:k5-interval-core}
For the conditional mean normalized deficit under the interval law, the column $d=0$ in Lemma~\ref{lem:k5-shared} may be replaced by
\[
\begin{array}{c|ccc}
 (h_1,h_2)\text{ at }a=2 &(1,1)&(1,2)\text{ or }(2,1)&(2,2)\\\hline
 \text{upper bound}&5051/10000&3466/10000&102/10000 .
\end{array}
\]
Thus for all cores and weights the conditional mean is at most $5051/10000$. Theorem~\ref{thm:k5-shared} holds with these smaller entries in the definition of $B(\mathcal K)$ and hence of $W$.
\end{theorem}
\begin{proof}
When $X=0$ the mean is nonpositive. Otherwise for $d=0$ the core is complete. At the indicated corner weights let $s_i$ be the conditional probability of missing precisely $C_i$ in the core. Every other further label costs at least $b$: it misses an auxiliary vertex or both $C$ vertices. As in Theorem~\ref{thm:k5-common-rigidity}, neither of the two groups contains an edge. Consequently the conditional probability of $Z=1$ is at most $1-Q(s_1)-Q(s_2)$. Subtracting the expected costs of the two slots and dividing by two bounds the conditional mean by
\[
 1-b/2+\sum_{i=1}^2\left((b-h_i)s_i-\tfrac b2 Q(s_i)\right).
\]
For $h=h_i$ each summand is bounded by
\[
 \max_{z\in\{0,1\}}
 \left\{\frac b2 H_0z+
 \frac{(b-h+\tfrac b2(\lambda-2zH_0))^2}{2b(1+\lambda-H_0)}\right\}.
\]
Indeed, replace the maximum of the two squares by $(s_i-z)^2$ in each branch and complete the square over the real line. The resulting bounds on the full mean round upward to $505087,346561,10174$ millionths respectively. The supplementary verifier \texttt{verify\_k5\_overlap.py} checks the rational sum, all three bounds and the finite identity used in the rigidity argument. Interpolation is valid because the conditional sample law for the fixed core does not depend on the chosen corner. The other columns of Lemma~\ref{lem:k5-shared} are already below $5051/10000$. The proof of Theorem~\ref{thm:k5-shared} now applies with the smaller conditional bounds, retaining its singleton penalty.
\end{proof}

The finite rigidity theorem concerns cores tested on literally the same further vertices. The conditional laws for different interval cores need not coincide, so applying the factor $1-\tau^2$ directly to their average would require an additional coupling argument.

The minimum uncut fraction below gives a formal relaxation. Theorem~\ref{thm:k5-selected-support} shows that it vanishes for the present selection. Corollary~\ref{cor:k5-neighborhood-loss} retains the stronger conditional estimate from the proof.

\begin{theorem}[A simultaneous cut penalty in the interval law]\label{thm:k5-reverse-cut}
Use the improved $B,W$ from Theorem~\ref{thm:k5-interval-core} with the row decomposition. Select the cores satisfying
\[
 d=0,\quad U\text{ false},\quad
 B(\mathcal K)\le\mathbb E[P\mid\mathcal K].
\]
Give each selected core weight $\omega=r_{00}/\sum r_{ij}$ and all other cores weight zero. Let $p_*=\mathbb E\omega$. When $p_*>0$, reweight the joint law of the core and one further label $f$ by $\omega/p_*$. Conditional on $f$ in this law, give each unordered pair of $C$ labels the probability that it is the core pair. Write $\tau_f$ for the minimum total weight of uncut pairs over bipartitions of $C$, and $\bar\tau$ for its mean over $f$ in the reweighted law. Put $\bar\tau=0$ if $p_*=0$. Then
\[
 \Delta\le-\frac7{1000}m+
 A_I\left(\mathbb E W-\frac{p_*\bar\tau^2}{10}
 -\frac12\mathbb P(J)\right)+O(N^2\epsilon_N).
\]
Thus the stability test in Theorem~\ref{thm:k5-shared} remains sufficient with $\mathbb E W$ replaced by $\mathbb E W-p_*\bar\tau^2/10$. All quantities in this test are determined by the interclass graph and the sampling law.
\end{theorem}
\begin{proof}
For a selected core put $u_*=1-s_1-s_2$, defining the two groups by missing exactly $C_i$ even when $X=0$. At the corner $(1,1)$ we claim that the conditional mean is at most
$5051/10000-u_*^2/10$. This is positive and hence automatic for $X=0$. Otherwise write $x_i=s_i-1/2$. In the preceding proof the bound at this corner expands to
\[
 \frac{1+\lambda+H_0}{2}+
 \sum_{i=1}^2\left(H_0|x_i|-(1+\lambda-H_0)x_i^2\right).
\]
Retain $-x_i^2/5$ from each term. Completing the remaining squares gives the constant
\[
 \frac{1+\lambda+H_0}{2}+
 \frac{H_0^2}{2(1+\lambda-H_0-1/5)}<\frac{5051}{10000},
\]
using $H_0<9581/10^6$. Since $x_1+x_2=-u_*$, the claim follows. Interpolation on selected cores therefore saves $\omega u_*^2/10$ from $W=B$; on other cores keep the previous estimate. No singleton penalty is lost because $J$ is impossible on selected cores.

Finally partition $C$ according to adjacency to $f$. If the core pair is uncut by this partition, $f$ cannot be in either of the two groups. Conditioning first on $f$ gives $\bar\tau\le\mathbb E[\omega u_*]/p_*$ for $p_*>0$, because reweighting by the core alone preserves the conditional law of $f$ given the core. Hence $\mathbb E[\omega u_*^2]\ge p_*\bar\tau^2$. Applying the unconditional transfer as in Theorem~\ref{thm:k5-shared} proves the inequality. This reversal of conditioning permits different cores to have different distributions of further labels.
\end{proof}

\subsection{Exact arithmetic cuts and nearly bipartite source pairs}

The cut in Theorem~\ref{thm:k5-reverse-cut} may depend on the further label. Nevertheless its mass is constrained by a single finite graph. We first solve two cut problems on the small types. All masses below are measured relative to the full source law, even when only a fraction of the rows is retained.

Encode a nonempty subset $s$ of $S$ by the integer with bits $0,\ldots,6$ in increasing prime order. For $s<t$ disjoint put
\[
 w^{\rm all}_{st}=w_sw_t/T,\qquad
 w^{00}_{st}=w^{\rm all}_{st}
 \sum_{\text{rows on }s,t}r_{00}/D_0,
\]
with zero weights elsewhere. A cut is identified with its set of crossing edges. Write $w^j(B)$ for the mass of a set of edges and $M_j$ for the maximum cut mass.

\begin{lemma}[Exact cuts of the small types]\label{lem:k5-typecut}
For either weight system there is a unique maximum cut $B_j$ on the positive edges. Every cut $B$ satisfies
\[
 w^j(B\mathbin{\triangle}B_j)\le K_j(M_j-w^j(B)).
\]
The following constants are sharp:
\[
\begin{array}{c|c|c|c}
 j&\text{total mass}&M_j&K_j\\\hline\noalign{\vskip4pt}
 \mathrm{all}&1&\dfrac{4398977}{6778175}&1060\\[6pt]
 00&\dfrac{1505983803531613}{3389087500000000}&
 \dfrac{1081925178287999}{3389087500000000}&\dfrac{47287573863}{335883923}
\end{array}
\]
In both cases the gap to the next distinct cut mass is $1/6778175$.
\end{lemma}
\begin{proof}
The following are the finite certificate data. In each hexadecimal mask, bit $s$ gives the side of vertex $s$, numbering bits from zero at the right. Bits on isolated vertices are immaterial.
\[
\begin{array}{c|l}
\mathrm{all}&\mathtt{5d5d5d455d4555455d555d455d454544}\\
00&\mathtt{555111904014105457fbfdff1054f0f4}
\end{array}
\]
These masks give $B_j$. To verify the inequality, write $K_j=k/l$ and multiply the weights on $B_j$ by $k-l$ and the others by $k+l$. For a competing cut losing mass $u$ from $B_j$ and gaining mass $v$ outside it, the desired inequality is exactly $(k-l)u\ge(k+l)v$. It therefore suffices to check optimality of the displayed masks for the modified weights. The following respective competitors attain equality with positive loss:
\[
 \mathtt{5d5d5d455d5555455d5555455d454544},\qquad
 \mathtt{555111904114105457fbfdff1054f0f4}.
\]

Here are details of the integer enumeration in \texttt{verify\_k5\_typecut.py}. Clear denominators by multiplying by $D_0\sum_{s<t,\ s\cap t=\varnothing}W_sW_t$, where $W_s=(\prod_{p\in S}p)w_s$ and the indices are nonempty. Minimize uncut weight with vertex $1$ fixed on side zero. Store the already incurred cost and the two costs of placing each remaining vertex against the fixed vertices. The sum of the smaller costs plus the incurred cost is a lower bound. Whenever the difference between a vertex's two costs in absolute value is at least its weighted degree among remaining vertices, assign it to a cheaper side: changing to this side can increase its remaining cost by at most that degree. Otherwise branch on both sides for a vertex of largest remaining weighted degree. After an assignment add its cost and update the costs of its remaining neighbors. Prune a branch when its lower bound reaches the best feasible cost. This checks the two original and two modified optima. For the original weights fix in turn each other nonisolated vertex opposite its displayed choice, keeping vertex $1$ fixed and including the cost between the two fixed vertices. The minimum increase across these runs is $1/6778175$ after normalization in both systems. This proves the gap and uniqueness up to reversal on nonisolated vertices.
\end{proof}

\begin{theorem}[Transfer of cut stability to interval labels]\label{thm:k5-cut-transfer}
Under the unselected joint law, condition on a further label $f$ of positive probability. For $j=\mathrm{all}$ use the conditional law of the $C$ pair; for $j=00$ weight it by $r_{00}/\sum r_{ij}$ on each row without renormalizing. Denote this measure by $\nu_f^j$, and lift $B_j$ to labels by their small types. Then every cut $B$ of $C$, possibly depending on $f$, satisfies
\[
 \nu_f^j(B)\le M_j,\qquad
 \nu_f^j(B\mathbin{\triangle}B_j)\le K_j(M_j-\nu_f^j(B)).
\]
Both constants remain sharp. The same statements hold without conditioning on $f$.
\end{theorem}
\begin{proof}
The marginal distribution of $f$ is independent of the row. At each tail prime dividing $f$ no $C$ slot can be occupied. At every other tail prime the two $C$ slots are mutually exclusive with probability $1/p$ each, since the further slot has been excluded. The auxiliary slots have been marginalized out. Color the small types by their least prime. Disjoint types have different colors. For each available tail prime choose at most one of these seven colors, each with probability $1/p$, independently over primes. Give every type the tail of its color, then independently draw one uniform label in each resulting full type. This gives simultaneous representatives of all small types with exactly the required two-label marginal on every positive edge. No independence between the different edges is needed.

Pull the label cut back to the representatives. Its expected mass and expected disagreement with $B_j$ are exactly the two corresponding label masses, by the edge marginals. Apply Lemma~\ref{lem:k5-typecut} before taking expectations. Type-constant cuts realize both the optimum and the sharp-factor witnesses. Averaging proves the unconditional assertion.
\end{proof}

\begin{corollary}[Bipartite subgraphs on the residual class $C$]\label{cor:k5-C-bipartite}
Uniformly in the interval start, the maximum size of a bipartite subgraph of $H_I[C]$ is
\[
 \frac{4398977}{6778175} A_I+O(N^2\epsilon_N).
\]
If $G$ is any such subgraph and $G_0$ is the host cut lifted from $B_{\rm all}$, then
\[
 |E(G)\mathbin{\triangle}E(G_0)|\le
 1060\left(\frac{4398977}{6778175} A_I-e(G)\right)+O(N^2\epsilon_N).
\]
\end{corollary}
\begin{proof}
Extend a bipartition of $G$ to all of $C$ and let $G'$ be the full host cut. Multiplication of the unconditional full pair law by $A_I$ counts the corresponding truncated edges up to $O(P_YN)$, uniformly for any set of pairs. Removing conflicts above $Y$ costs $O(N^2\epsilon_N)$. Apply Theorem~\ref{thm:k5-cut-transfer} to $G'$ and its disagreement with $G_0$, then add the $e(G')-e(G)$ omitted edges. The lifted cut supplies the lower bound.
\end{proof}

\begin{theorem}[An arithmetic lower bound for the cut penalty]\label{thm:k5-arithmetic-penalty}
Use the selection and weights $\omega$ of Theorem~\ref{thm:k5-reverse-cut}. Write $p=p_*$, $M=M_{00}$, $K=K_{00}$, and let $q$ be the unnormalized selected mass outside the fixed lifted cut $B_{00}$, that is,
$q=\mathbb E[\omega\mathbf1_{\{C_1C_2\notin B_{00}\}}]$. Put
\[
 L=\max\left\{0,\ p-M,\ \frac{2q-(K-1)(M-p)}{K+1}\right\}.
\]
Then $p\bar\tau\ge L$. In particular, writing $L^2/p=0$ when $p=0$, we have
\[
 \Delta\le-\frac7{1000}m+
 A_I\left(\mathbb E W-\frac{L^2}{10p}-\frac12\mathbb P(J)\right)
 +O(N^2\epsilon_N).
\]
If $\bar\tau=o(1)$ then $p\le M+o(1)$. If also $p\ge M-o(1)$, the selected measure differs from the restriction of the unselected $00$ measure to $B_{00}$ by $o(1)$ in total mass of the absolute difference.
\end{theorem}
\begin{proof}
For each $f$ choose a maximum cut of the selected conditional graph, arbitrarily if its selected mass vanishes. Integrate using the original distribution of $f$. The selected mass left uncut is $e=p\bar\tau$, by the reweighting in Theorem~\ref{thm:k5-reverse-cut}. The selected measure is dominated by the unselected $00$ measure. Thus the integrated unselected crossing mass $c$ is at least $p-e$ and at most $M$. Of that crossing mass at least $q-e$ lies outside $B_{00}$. If $v$ is the mass gained outside $B_{00}$ and $u$ that lost inside it, Theorem~\ref{thm:k5-cut-transfer} gives $u+v\le K(M-c)$ and $u-v=M-c$. Hence
\[
 2(q-e)\le2v\le(K-1)(M-c)\le(K-1)(M-p+e).
\]
Rearranging and using $e\ge p-M$ proves the bound. In the final regime $p=M+o(1)$ and $q=o(1)$, so the absolute difference has mass $M-p+2q=o(1)$.
\end{proof}

\subsection{The support of the selected law and forced missing edges}

For the particular thresholds in Theorem~\ref{thm:k5-reverse-cut}, the selected law is always bipartite. Thus replacing the partition given by adjacency to a further label by a best partition loses information. We determine a support bound and retain the actual adjacency information instead.

\begin{lemma}[A restriction on the pattern score]\label{lem:k5-score-filter}
Fix a core with $d=0$ and $U$ false. Let $s_i$ be the probability that a further slot misses exactly $C_i$ among core vertices. Put $t_i=\min(s_i,1-s_i)$, $\lambda=1/1999$, $H=9581/10^6$ and
\[
 \phi(t)=2\big((1+\lambda)t(1-t)+H(1-t)^2\big).
\]
Then
\[
 \mathbb E[P\mid\mathcal K]\le
 \tfrac12(\phi(t_1)+\phi(t_2))
 \le\phi((t_1+t_2)/2)<50509/100000.
\]
\end{lemma}
\begin{proof}
For each $i$ let $I_i$ indicate that exactly one of the two further slots misses precisely $C_i$. Then $P\le(I_1+I_2)/2$. Indeed the disjoint $CF$ matching gives both indicators. With $d=0$ the only other positive possibilities in the table of Lemma~\ref{lem:k5-signed-pattern} are a $CF$ pair and a disjoint auxiliary-to-$F$ pair, or three $CF$ pairs. Each has a singleton group represented once and score at most $1/2$. By Lemma~\ref{lem:k5-two-visits},
$\mathbb E[I_i\mid\mathcal K]\le2(s_i-Q(s_i))\le\phi(t_i)$.
Concavity gives the second inequality. The maximum over the real line is
\[
 (1+\lambda+H)/2+H^2/(2(1+\lambda-H))<50509/100000 .
\]
\end{proof}

\begin{theorem}[Selected support and loss on the residual cut]\label{thm:k5-selected-support}
For the weights and selection of Theorem~\ref{thm:k5-reverse-cut}, in both the full and odd-label problems,
\[
 \bar\tau=0,\qquad
 p_*\le\frac{19083664864179}{847271875000000},\qquad
 p_*A_I\le\frac{268}{1000}m_{CF}+O(N^2\epsilon_N).
\]
In particular the lower bound $L$ of Theorem~\ref{thm:k5-arithmetic-penalty} vanishes and the regime $p_*=M_{00}+o(1)$ cannot occur.
\end{theorem}
\begin{proof}
Write $(a,b,c,d')=(r_{00},r_{01},r_{10},r_{11})$ for the four integer entries of a row. A positive contribution to $p_*$ requires $a>0$ and
\[
 B=\frac{5051a+3466(b+c)+102d'}{10000(a+b+c+d')}\le50509/100000
\]
by Lemma~\ref{lem:k5-score-filter}. Exactly $33$ of the $1969$ rows pass these necessary tests. Every one has its two types on opposite sides of the cut with hexadecimal mask
\[
 \mathtt{1101115011414571114140610141048},
\]
using the convention of Lemma~\ref{lem:k5-typecut}. The same partition therefore cuts every selected pair of positive weight, even conditional on the further label. Summing $w_sw_t a/(TD_0)$ over the surviving rows gives the displayed bound on $p_*$. This is an upper bound, since selection still depends on the labels.

For a surviving row let $n$ be the largest integer in $[0,495000]$ with $\phi(n/10^6)<B$, and put $r=2n/10^6$. For all these rows $\phi(0)<B\le\phi(495/1000)$ and $n>0$. The polynomial is increasing up to $495/1000$. On selection the score bound implies that $s_1+s_2\ge t_1+t_2\ge r$. Hence the selection indicator is bounded by the conditional expected number of missing $CF$ pairs to one further slot divided by $r$. This last bound also holds on unselected cores.

After multiplication by $A_I$, a surviving row contributes at most its source scale $N^2J_{23,Y}w_sw_t a/(9D_0)$ times the expected missing count divided by $r$. For a fixed $C$ type $s$, dividing by the ordinary $CF$ scale $N^2J_{23,Y}w_su/9$ gives the total coefficient
\[
 \sum_{\text{surviving rows incident to }s}
 \frac{a W_t}{D_0 W_0 r}<\frac{268}{1000},
\]
where $t$ is the other type. Only one further slot was used. The verifier \texttt{verify\_k5\_selection.py} counts the rows, checks the mask and total mass, and uses integer bisection and rational arithmetic for all these comparisons. The maximum coefficient rounds upward to $267615$ millionths. Applying the pair marginal transfer and allowing the usual large-prime error proves the claim.
\end{proof}

\begin{corollary}[A nonzero correction from the actual neighborhoods]\label{cor:k5-neighborhood-loss}
On selected cores put $u_*=1-s_1-s_2$, and set $u_*=0$ elsewhere. In both interval problems,
\[
 \Delta\le-\frac7{1000}m+
 A_I\left(\mathbb E W-\frac1{10}\mathbb E[\omega u_*^2]
 -\frac12\mathbb P(J)\right)+O(N^2\epsilon_N).
\]
The stability conclusion of Theorem~\ref{thm:k5-shared} holds with $\mathbb E W$ reduced by $\mathbb E[\omega u_*^2]/10$. The correction can be bounded away from zero even though $\bar\tau=0$.
\end{corollary}
\begin{proof}
Keep the conditional saving in the proof of Theorem~\ref{thm:k5-reverse-cut} before minimizing over bipartitions. For the last assertion take the canonical cut, color $C$ by the mask of Theorem~\ref{thm:k5-selected-support}, and split $F$ by position in $I$ into consecutive portions of relative lengths $0.45,0.45,0.10$. Delete all edges between the first portion and color zero, between the second and color one, and between the last and all of $C$.

Consider a surviving row on types $1,42$ with $B<0.36$, whose existence and positive $a$ are checked by the verifier. The two colors differ, so $U$ is false and $u_*\ge0.10-O(P_Y/N)$ whenever selected. With probability $1-O(\epsilon_N)$ the core has $d=0$. Conditional on the core, the two further labels fall in opposite first and second portions with probability $2(0.45)^2+O(P_Y/N)$ by full-type counting. Except for large-prime conflicts this gives the disjoint matching of score one. The conditional probability of such conflicts tends to zero in probability over the cores by the unconditional large-prime bound and Markov's inequality, also for this fixed positive-mass row. Thus selection holds with probability tending to one on that row. Its contribution to $\mathbb E[\omega u_*^2]$ has positive lower limit. This example is a subgraph of the canonical cut; it establishes positivity of the correction alone.
\end{proof}

\subsection{Completion from the interclass graph}

Fix the retained interclass graph $J_0$ with $m$ missing host edges. Put $r=4$ in the full problem and $r=3$ on odd labels. Only $C$ and $F$ admit internal host edges. We ask how many of these can be added, using all interclass neighborhoods without selecting rows.

\begin{theorem}[A matching bound for completion]\label{thm:k5-completion}
Discard any internal host edge $e$ for which $J_0+e$ contains a $K_{r+1}$. Write $V_C,V_F$ for the remaining edge sets. In a bipartite graph $\Gamma$ on these sets join $e$ to $f$ if $J_0+e+f$ contains a $K_{r+1}$. Let $\nu$ be its maximum matching size. Every $K_{r+1}$-free completion satisfies
\[
 \Delta\le |V_C|+|V_F|-\nu-m.
\]
If deleting $b_C,b_F$ edges respectively makes the two remaining internal graphs triangle-free, the maximum excess is within $b_C+b_F$ of this bound. In particular the bound is exact when both are triangle-free.
\end{theorem}
\begin{proof}
The internal edges chosen form an independent set of $\Gamma$. Its maximum size is $|V_C|+|V_F|-\nu$ by the bipartite matching theorem. Take such a set and remove the indicated triangle deletions. Any forbidden clique now uses at most two vertices in each residual class and at most one in each auxiliary class. It needs at least one internal edge. With just one, that edge would have been discarded. With two, the two edges would be adjacent in $\Gamma$.
\end{proof}

Partition $C$ by position in $I$ into consecutive portions of fixed positive relative lengths $x_i$ summing to one, and independently partition $F$ by lengths $y_j$ in the same manner. Each partition cuts the original interval with rounding at its endpoints. Let $H$ be a fixed bipartite graph on the two index sets without isolated vertices. Retain precisely the host pairs on the $CF$ cut whose indices are adjacent in $H$. Allow arbitrary deletions on the other cuts subject to one condition: in a subinterval of relative length $\eta>0$ all vertices of $D$ and, when present, $E'$ retain every interclass host edge incident to them. Here $E'$ denotes even labels avoiding three.

On each side of $H$ join distinct indices if their neighborhoods in $H$ are disjoint. Write $H_C,H_F$ for the resulting graphs and put
\[
 a_C=\sum_{ii'\in E(H_C)}x_ix_{i'},\qquad
 a_F=\sum_{jj'\in E(H_F)}y_jy_{j'},\qquad
 t=1-\sum_{ij\in E(H)}x_i y_j,
\]
counting each edge once.

\begin{theorem}[Optimal completion for interval portions]\label{thm:k5-portions}
Suppose $H_C$ and $H_F$ are triangle-free. In both problems the maximum excess over the allowed completions of this fixed interclass graph is
\[
 \Delta_{\max}=2A_I a_C+2B_I a_F-m+O(N^2\epsilon_N).
\]
In particular every such completion satisfies
\begin{equation}\label{eq:k5-portions-loss}
 \Delta\le-\frac{12487}{344263}m_{CF}-(m-m_{CF})+O(N^2\epsilon_N).
\end{equation}
The constants may depend on the portions and $\eta$ but are uniform in the interval start and the allowed auxiliary deletions.
\end{theorem}
\begin{proof}
Add every internal host edge between portions joined by $H_C$ or $H_F$. The graph on residual indices with edges from $H,H_C,H_F$ is triangle-free. Triangles on one side are excluded by hypothesis, and a triangle meeting both sides contradicts disjointness of the neighborhoods of its two same-side vertices. Thus the residual clique number is at most two, and the auxiliary classes add at most $r-2$ vertices. Each portion contains its prescribed fraction of every full type up to $O(P_Y/N)$ in proportion. The pair marginals and large-prime estimate give internal counts $2A_I a_C$ and $2B_I a_F$ up to $O(N^2\epsilon_N)$, the factor two accounting for both orders.

Conversely, only $O(N^2\epsilon_N)$ internal edges outside these lists survive the first discard in Theorem~\ref{thm:k5-completion}. To see this, consider two $C$ portions having a common neighboring $F$ portion, allowing the two $C$ portions to coincide. Prescribe compatible nonempty small types for the two $C$ slots and the empty small type for an $F$ slot in the common portion. Add a $D$ slot and, in the full problem, an $E'$ slot, both of empty type on $S$ and restricted to the stipulated subinterval. For two $F$ portions with a common neighboring $C$ portion, take empty types in $F$, type $\{5\}$ in the common $C$ portion, and the same auxiliaries. The no-isolate condition covers coinciding portions. All slots are compatible through $23$.

Assign the tail primes by Lemma~\ref{lem:primewise-clique-coupling} and draw independent labels within full types in the prescribed portions. Each pair marginal is dominated by a fixed multiple of the corresponding unrestricted marginal since all lengths are fixed and positive. Hence any conflict above $Y$ has total probability $O(\epsilon_N)$. Each particular compatible pair of source labels in these portions has probability at least a constant times $N^{-2}$ by the same type counts and the compatible pair law. If it is a surviving host edge, every realization with that pair must have a large-prime conflict: otherwise all other pairs are retained interclass edges and adding the source edge gives a forbidden clique. Summing over the fixed type and portion choices proves the upper bound.

Finally, with $u=w_\varnothing$,
\[
 A_I/B_I=1355635/1824768<1,\qquad
 k_0=(1-u)/u=344263/331776>1.
\]
The missing $CF$ count is $2k_0 B_I t+O(N^2\epsilon_N)$. Give the residual indices weights $x_i,y_j$ of total mass two. Their triangle-free graph has weighted edge sum at most one by Mantel's theorem applied to integer blow-ups and then by continuity. Hence $a_C+a_F+1-t\le1$. The internal gain is at most $2B_I t+O(N^2\epsilon_N)$, proving \eqref{eq:k5-portions-loss} since $1-1/k_0=12487/344263$.
\end{proof}

For two portions on each side retain only opposite-index $CF$ pairs. With lengths $x,1-x$ and $y,1-y$ the maximum excess is
\[
 2A_I x(1-x)+2B_I y(1-y)-m+O(N^2\epsilon_N).
\]
At $x=y=1/2$ with all auxiliary cuts intact this gives a case beyond the sufficient score test of Corollary~\ref{cor:k5-neighborhood-loss}. When the two $C$ labels are in opposite halves, $U$ is false and $d=0$ except for large-prime conflicts. Opposite halves for the further slots give a disjoint matching of missing pairs and score one except for such conflicts. By uniform type counts and Markov's inequality on the conditional conflict probability, the conditional score mean is at least $0.49$ on all but $o(1)$ of these cores. There $W\ge0.49r_{00}/\sum r_{ij}$ since the interpolated bound has first coefficient $0.5051$. Opposite halves occur with probability $1/2+o(1)$ in every fixed row. Thus $\mathbb E W\ge(0.49/2)(1505983803531613/3389087500000000)-o(1)>0.10$ for large $N$ by Lemma~\ref{lem:k5-typecut}. The correction $\mathbb E[\omega u_*^2]/10$ is at most $0.003$ by Theorem~\ref{thm:k5-selected-support}. A singleton missing pair is impossible without a large-prime conflict, since the number of same-index pairs among the four crossing pairs is even. Consequently $\mathbb P(J)=o(1)$ and $R\le4$ makes the earlier test fail.

\subsection{Arbitrary portion graphs and the sharp deficit coefficient}

The triangle restrictions in Theorem~\ref{thm:k5-portions} can be removed from its deficit estimate. For its completion formula they are necessary. We first give a weighted inequality independent of the interval problem.

\begin{lemma}[Mass of pairs with disjoint neighborhoods]\label{lem:k5-disjoint-mass}
Let $H$ be any finite bipartite graph with positive weights $x_i,y_j$ summing to one on each side. Write $d_i=\sum_{j\sim i}y_j$, $e_j=\sum_{i\sim j}x_i$ and $t=1-\sum_{ij\in E(H)}x_i y_j$. Put
\[
 a_C=\tfrac12\sum_{N(i)\cap N(i')=\varnothing}x_i x_{i'},
 \qquad a_F=\tfrac12\sum_{N(j)\cap N(j')=\varnothing}y_j y_{j'}.
\]
The sums use ordered indices and include the diagonal for isolated vertices. Then
\[
 t-a_C-a_F\ge
 D_H:=\tfrac12\sum_{ij\in E(H)}x_i y_j
 \frac{(d_i-e_j)^2}{d_i e_j}\ge0.
\]
Equality $a_C+a_F=t$ holds exactly when each component containing an edge is complete bipartite with equal total weights on its two sides.
\end{lemma}
\begin{proof}
For $d_i>0$ the mass of left vertices sharing a neighbor with $i$ is the mass of $\bigcup_{j\sim i}N(j)$. This is at least the average $\sum_{j\sim i}y_j e_j/d_i$. Isolated vertices contribute zero to the sharing probability. Multiplying by $x_i$ and summing, and doing the same on the right, gives
\[
 2-2a_C-2a_F\ge
 \sum_{ij\in E(H)}x_i y_j(e_j/d_i+d_i/e_j)=2(1-t)+2D_H.
\]
Equality in the averaging step requires every participating neighborhood to equal its union, by positivity of the weights. Thus along every path all vertices on the same side have identical neighborhoods, giving complete bipartite components. Vanishing of $D_H$ then says exactly that each nontrivial component is balanced in weight. Conversely these conditions give equality.
\end{proof}

Keep the interval portions and auxiliary subinterval of Theorem~\ref{thm:k5-portions}, allowing isolated indices. We also allow the portion graph and lengths to depend on $N$. Let $\ell$ be the shortest relative length on either side, and keep $\eta>0$ fixed. From the prescribed $CF$ edges and the required interclass edges incident to the stipulated auxiliary vertices, allow at most $\delta N^2$ further deletions in total. No $CF$ edge on a nonedge of $H$ is allowed. Other auxiliary deletions are unrestricted. All missing counts below are actual counts after deletions.

\begin{theorem}[Uniform deficit for arbitrary portion graphs]\label{thm:k5-arbitrary-portions}
In both interval problems, put $R_0=A_I/B_I=1355635/1824768$ and $\mathcal E=N^2(\epsilon_N+\delta)/\ell$. Every admissible completion satisfies
\begin{align*}
 \Delta\le{}&-\frac{12487}{344263}m_{CF}-(m-m_{CF})\\
 &-2B_I\big((1-R_0)a_C+D_H\big)+O_\eta(\mathcal E).
\end{align*}
In particular the deficit estimate \eqref{eq:k5-portions-loss} holds for every fixed portion graph with the original retention conditions. Its coefficient $12487/344263$ cannot be increased uniformly, even for two portions on each side without isolated indices. When $\epsilon_N+\delta=o(\ell)$ the error is $o(N^2)$.
\end{theorem}
\begin{proof}
It suffices to consider $\ell\ge\epsilon_N$, since otherwise the error dominates all terms. Each full type has proportion $x_i+O(P_Y/N)$ in portion $i$, and analogously for $y_j$. Thus the total variation error over a partition is $O(P_Y/(N\ell))$. Each prescribed portion has at least half its nominal proportion for large $N$, since $P_Y/N=o(\epsilon_N)$. Pair counting as in Theorem~\ref{thm:k5-portions}, now including isolated diagonals, gives at most
\[
 2A_I a_C+2B_I a_F+O_\eta(\mathcal E)
\]
host edges on the disjoint-neighborhood lists, and
$m_{CF}=2k_0 B_I t+O_\eta(\mathcal E)$ with $k_0=344263/331776$.

To bound internal edges outside the lists without summing errors over all portions, sample the two source labels on the whole interval. Use the compatible pair law for each fixed pair of small types, adjoining the opposite residual slot and the auxiliary slots as in the upper bound of Theorem~\ref{thm:k5-portions}. First draw the full types jointly and the source labels within their types. Restrict the auxiliary labels to the stipulated subinterval. If the two source portions have a common neighbor, choose one such neighboring portion deterministically from their indices, and draw the opposite residual label uniformly within its full type there. Otherwise leave this label unrestricted.

Relative to unrestricted draws the resulting joint density is at most $O_\eta(1/\ell)$: the auxiliary restrictions cost a fixed factor, and only one label is restricted to a varying portion. This comparison holds conditionally on the source labels and full types. Under unrestricted draws the probability of a large-prime conflict is $O(\epsilon_N)$ and that of hitting a further deletion is $O(\delta)$, by the uniform $O(N^{-2})$ bound for each prescribed pair of labels. Thus the union of these events has probability $O_\eta((\epsilon_N+\delta)/\ell)$ after restriction. If the source is a present internal edge outside the lists, one of these events is necessary to prevent a forbidden clique. Each such source pair has marginal probability $\gg N^{-2}$ for its fixed small types. Summing only over small types proves the claimed $O_\eta(\mathcal E)$ bound on the unlisted gain.

Consequently $\Delta\le 2B_I(R_0a_C+a_F)-m+O_\eta(\mathcal E)$. Lemma~\ref{lem:k5-disjoint-mass} and the formula for $m_{CF}$ give the result.

For sharpness take the two-portion example of Theorem~\ref{thm:k5-portions} with opposite-index edges retained, all auxiliary cuts intact, and lengths $x,1-x$ and $y,1-y$. Set $x=z^2$, $y=1-z$ for fixed $0<z<1/2$. Then $t=z^2+z-2z^3$. The ratio of the optimal internal gain to $m_{CF}$ tends as $N\to\infty$ to
\[
 \frac{R_0z^2(1-z^2)+z(1-z)}{k_0(z^2+z-2z^3)}.
\]
Letting $z\downarrow0$ gives $1/k_0$, proving sharpness of the coefficient in \eqref{eq:k5-portions-loss}.
\end{proof}

\begin{theorem}[Criterion for the completion formula]\label{thm:k5-portion-converse}
For fixed portions with the original retention conditions and no isolated indices,
\[
 \Delta_{\max}=2A_I a_C+2B_I a_F-m+o(N^2)
\]
holds if and only if both $H_C$ and $H_F$ are triangle-free. If either contains a triangle, the right side without its error term exceeds $\Delta_{\max}$ by $\Omega(N^2)$.
\end{theorem}
\begin{proof}
Sufficiency follows from Theorem~\ref{thm:k5-portions}. For necessity fix a triangle of portion indices in one of the two graphs. Sample a vertex in each of its three portions, using the three small types $\{5\},\{7\},\{11\}$ respectively on the $C$ side, or three empty types on the $F$ side. Add one stipulated $D$ slot and, when present, one stipulated $E'$ slot, both of empty type on $S$. Use the primewise coupling for all slots. With probability $1-O(\epsilon_N)$ all pairs are host edges, since the lengths are fixed. Every pair involving an auxiliary is then retained. At least one of the three internal edges must be absent, or the sample would be a forbidden clique. Each particular internal pair has probability $O(N^{-2})$ in its two slots, so $\Omega(N^2)$ host edges on the lists must be omitted. The gain outside the lists is only $O(N^2\epsilon_N)$ by the preceding proof. This proves necessity.
\end{proof}

The supplementary verifier \texttt{verify\_k5\_portion\_loss.py} checks the weighted inequality and its equality criterion on all bipartite index graphs with one to three vertices per side for two weight choices, including isolated vertices. The proofs above apply to arbitrary finite sizes.

\subsection{Arbitrary deletions on the auxiliary cuts}

We remove the protected auxiliary subinterval under a condition involving only the residual portion graph. Use the portions, weights and bipartite graph $H$ of Lemma~\ref{lem:k5-disjoint-mass}, permitting isolated indices. For a set $S_0$ of left indices let
\[
 x(S_0)=\sum_{i\in S_0}x_i,\qquad
 h(S_0)=\sum_{i\in S_0}x_i(1-d_i),\qquad
 \Phi(H)=\max_{S_0}\{x(S_0)^2-4h(S_0)\}.
\]
In particular $\Phi(H)\ge0$. This quantity can be computed by testing just the prefixes in increasing order of $1-d_i$, including the empty prefix. Indeed, among fractional choices of prescribed mass, filling indices in that order minimizes $h$. Along each partially filled index the objective is convex in the mass, so some endpoint attains the maximum.

\begin{lemma}[Two copies of each portion]\label{lem:k5-two-copies}
Make two copies of every index on each side and mark each copy either available or unavailable. Let $L_C,L_F$ denote the sums of the weights of unavailable copies on the respective sides, counting both copies. For ordered left indices $i,i'$ give the pair score one unless the first copy of $i$ and second copy of $i'$ are both available and they have a common right neighbor with at least one available copy. In the latter case give score zero. Let $X_0$ be the mean score under weights $x_ix_{i'}$ and define $Z_0$ symmetrically on the right. For $0<\alpha\le\beta\le2\alpha$,
\[
 \alpha X_0+\beta Z_0\le
 \alpha L_C+\beta L_F+2\beta t+(\beta-\alpha)\Phi(H).
\]
\end{lemma}
\begin{proof}
Let $S_0,T_0$ be the sets with neither copy available and put $v=x(S_0)$, $w=y(T_0)$. Erase all edges of $H$ incident with either set to form $H'$. Its missing mass satisfies
\[
 t'\le t+v-h(S_0)+w.
\]
Use primes for the disjoint-neighborhood masses in $H'$. Pairs with disjoint neighborhoods there have total left mass $2a'_C$. Among the remaining pairs both indices have an available copy, so a positive score requires an unavailable copy at a singly unavailable index. The union bound gives $X_0\le2a'_C+L_C-2v$, and $Z_0\le2a'_F+L_F-2w$. Since $2a'_C\ge2v-v^2$ by isolation of $S_0$, Lemma~\ref{lem:k5-disjoint-mass} gives
\begin{align*}
 \alpha(X_0-L_C)+\beta(Z_0-L_F)
 &\le 2\beta t'-(\beta-\alpha)(2v-v^2)-2\alpha v-2\beta w\\
 &\le 2\beta t+(\beta-\alpha)v^2-2\beta h(S_0).
\end{align*}
Now $2\beta\ge4(\beta-\alpha)$, proving the bound.
\end{proof}

\begin{theorem}[Stability without a protected subinterval]\label{thm:k5-unprotected}
Fix the portions and $H$ as above. Retain precisely the host edges of the $CF$ cut prescribed by $H$. Allow arbitrary deletions on every other interclass cut. In both interval problems every clique-free completion, with the forbidden clique of the respective problem, satisfies
\begin{align*}
 \Delta\le{}&-\frac{36}{1000}m_{CF}
 -\frac7{1000}(m-m_{CF})+\frac{258}{1000}B_I\Phi(H)
 +O(N^2\epsilon_N).
\end{align*}
Consequently, if $\Phi(H)\le t/4$, then
\begin{equation}\label{eq:k5-unprotected}
 \Delta\le-\frac4{1000}m_{CF}-\frac7{1000}(m-m_{CF})+O(N^2\epsilon_N).
\end{equation}
In particular this holds if every left index misses at least $4/17$ of the right mass. No triangle restriction is imposed on either disjoint-neighborhood graph.
\end{theorem}
\begin{proof}
Use the rows and auxiliary type choices in Theorem~\ref{thm:k5-joint-charge}. Assign the tail primes to the original slots exactly as there. Draw one label in $D$ and, when present, one in $E'$ without positional restrictions. For each of the two $C$ slots draw a label in every left portion within the full type of that slot, and similarly draw both $F$ slots in every right portion. All label choices are conditionally independent. The copies of one slot share its type; only pairs from distinct slots will be tested for compatibility.

For fixed portions the probability of any large-prime conflict between tested slots is $O(\epsilon_N)$ by the unrestricted pair laws, bounded reweighting and a finite union bound. Off this event all prescribed $CF$ pairs are present. If the auxiliary pair is present, or only one auxiliary is used, mark a copy available precisely when it is adjacent to all auxiliaries. A present source edge has score one in Lemma~\ref{lem:k5-two-copies}: an available common neighbor would complete the forbidden clique together with the auxiliaries. Thus that lemma bounds the weighted source gains. Charge the unavailable copies to their missing auxiliary incidences, with cost $\alpha$ per $C$ copy and $\beta$ per $F$ copy, multiplied by the portion weight. If the auxiliary pair itself is missing, simply pay $\alpha+\beta\le2\beta$ for it. This covers every source gain in that case.

Averaging over portion indices with the given weights restores the original single-slot and pair marginals up to $O(P_Y/N)$ for fixed portions, by full-type counting. Thus after summing with the original row scales, the source terms dominate $g_C+g_F$ up to the transfer error. The ratios on $DC,DF,EC,EF$ remain at most $993/1000$ by Theorem~\ref{thm:k5-joint-charge}, and the doubled $ED$ charge is at most $898/1000$. There is no direct $CF$ charge.

For the two remaining terms put
\[
 \lambda_0=\frac{2}{u^2}\sum_{s,t,z}w_sw_t\beta,\qquad
 R_0=A_I/B_I,\qquad k_0=(1-u)/u .
\]
The sums of the scaled $\alpha$ and $\beta$ weights are $A_I$ and $\lambda_0 B_I$ respectively. Hence the remaining cost is
\[
 2\lambda_0 B_I t+(\lambda_0-R_0)B_I\Phi(H).
\]
The joint certificate gives $1\le\lambda_0$, $\lambda_0/k_0<964/1000$ and $\lambda_0-R_0<258/1000$. Using $m_{CF}=2k_0B_I t+O(N^2\epsilon_N)$ and subtracting $m$ proves the first estimate. For $\Phi(H)\le t/4$ use
\[
 \frac{964}{1000}+\frac{258}{8000k_0}<\frac{996}{1000}.
\]
Finally, if $1-d_i\ge4/17$ throughout, then $v^2-4h(S_0)\le v^2-16v/17\le1/17$ for $0\le v\le1$, while $t/4\ge1/17$.
\end{proof}

For instance, with two equal portions on each side and only opposite-index pairs retained, $\Phi(H)=0$. The first estimate charges a deficit of $36/1000$ per missing $CF$ edge up to the error, even if every auxiliary vertex loses incident edges. The condition can also hold with fully connected left indices: if a left mass $1/10$ sees all right vertices and the rest sees none, the prefix test gives $\Phi(H)=1/100$ and $t=9/10$.

\begin{corollary}[Growing partitions and additional deletions]\label{cor:k5-unprotected-growing}
If the shortest portion has relative length $\ell$ and up to $\delta N^2$ further prescribed $CF$ edges are deleted, both estimates of Theorem~\ref{thm:k5-unprotected} hold with error
\[
 O\big(N^2(\epsilon_N+\delta)/\ell^2\big)
\]
and actual missing counts. The second estimate retains its hypothesis on the original $H$.
\end{corollary}
\begin{proof}
We may assume $\ell\ge\sqrt{\epsilon_N}$, since otherwise the bound is trivial. For each pair of distinct slots, sum the conflict probabilities over their portions. The restricted joint laws have disjoint positional supports for that pair and densities at most $O(\ell^{-2})$ relative to the unrestricted pair law. Thus the union costs $O(\epsilon_N/\ell^2)$, and the additional deletions cost $O(\delta/\ell^2)$ by the uniform pair bound. Only constantly many original slot pairs occur. Restoring the averaged marginals costs $O(P_Y/(N\ell))$ in total variation, and replacing the original $CF$ count by the actual count changes it by at most $\delta N^2$. These errors are absorbed as claimed.
\end{proof}

The supplementary verifier \texttt{verify\_k5\_unprotected.py} checks the rational comparisons and enumerates availability patterns for small portion graphs at both endpoints of the weight range.

\subsection{Simultaneous source edges and the sharp bound without protection}

The two scores in Lemma~\ref{lem:k5-two-copies} were maximized separately. A left pair and a right pair cannot always both be used: if all four crossing edges are present they give a four-clique, which also extends to a five-clique when a common even neighbor is present. Keeping this restriction eliminates $\Phi(H)$.

\begin{lemma}[Simultaneous two-copy inequality]\label{lem:k5-rectangle}
Use the weighted indices and availability marks of Lemma~\ref{lem:k5-two-copies}. Some unavailable left copies may additionally be marked exempt, of total weight $e$ counting both copies. Choose sets of ordered left and right pairs from their respective score-one lists, of masses $X,Z$. Impose the following restriction:
\begin{quote}
If both indices of a chosen left pair have neither copy available, its two used copies are not exempt, and the two used copies of a chosen right pair are available, then at least one of the four crossing index pairs is absent from $H$.
\end{quote}
For $0<\alpha\le\beta\le2\alpha$,
\[
 \alpha X+\beta Z\le\alpha L_C+\beta L_F+
 (\beta-\alpha)e+2\beta t .
\]
\end{lemma}
\begin{proof}
By linearity it suffices to take $\alpha=1$ and $\beta=1,2$. The first case follows from Lemma~\ref{lem:k5-two-copies}. Consider $\beta=2$. Let $S_0,T_0$ be the sets of indices with neither copy available. Write $v=x(S_0)$, $w=y(T_0)$, $A=1-v$, $B=1-w$, and $h=h(S_0)$. Let $p,z$ be the masses of chosen left and right pairs with both used copies available, and let $l$ be the mass of unchosen left pairs in $S_0\times S_0$.

If the unavailable masses of the two left copies are $v_1,v_2$, the mass of pairs using an unavailable copy is $v_1+v_2-v_1v_2\le L_C-v^2$. All pairs counted by $l$ are in this union. Thus
\begin{equation}\label{eq:k5-rectangle-basic}
 X-L_C\le p-v^2-l,\qquad Z-L_F\le z-w^2.
\end{equation}
Two available copies in a chosen pair have no common neighbor outside the opposite deleted set. Apply Lemma~\ref{lem:k5-disjoint-mass} to the graph remaining after removal of $S_0,T_0$, normalizing the two sides separately. Its missing mass before normalization is at most $t-h$. Therefore
\[
 2(t-h)\ge (B/A)p+(A/B)z.
\]
A term with zero denominator is taken as zero: if a side is empty its corresponding pair mass is zero and the inequality is immediate. Subtracting $4t$ in \eqref{eq:k5-rectangle-basic} with weights one and two gives
\begin{align*}
 X-L_C+2(Z-L_F)-4t
 \le{}&(1-2B/A)p+2(1-A/B)z\\
 &-v^2-2w^2-l-4h .
\end{align*}
Again omit terms with zero denominator. If $A\ge B$, the second term is nonpositive, and the first is at most $(A-B)^2\le w^2$ by $p\le A^2$. Suppose $A<B$. The first term is then nonpositive, and $1-A/B\le v$. Its second term is also at most $2B(B-A)$ since $z\le B^2$. Using $2B(B-A)-2w^2\le 2v$ alone would lose the required quadratic saving. Instead, when $z\ge v$, use the unnormalized estimate in the proof of Lemma~\ref{lem:k5-two-copies}, subtracting $l$ because all pairs of $S_0\times S_0$ were counted there. This gives
\[
 X-L_C+2(Z-L_F)-4t\le v^2-l-4h.
\]

To bound $l$, for each right index $j$ write $b_j$ for the mass of indices in $S_0$ not adjacent to $j$. Thus $\sum_j y_j b_j=h$. When $z>0$, some chosen available right pair $j,j'$ has $b_j+b_{j'}\le2h/z$, by averaging over these pairs with their original product weights. On $S_0\times S_0$ at most $2v(b_j+b_{j'})$ mass fails to see both right indices at both endpoints. Exempt used copies account for at most $ve\le e$ further mass. Every other pair must be unchosen. Hence
\[
 l+e\ge v^2-4vh/z.
\]
This proves the required bound when $z\ge v>0$. For $z<v$ the normalized estimate above gives at most $2vz-v^2-l-4h$. This is nonpositive if $2h\ge vz$, including $z=0$. Otherwise, after subtracting $e$, it is bounded by
\[
 2vz-2v^2-4h+4vh/z=2(v-z)(2h/z-v)\le0 .
\]
This completes the proof.
\end{proof}

\begin{theorem}[Sharp portion deficit with unrestricted auxiliary deletions]\label{thm:k5-unconditional-portions}
In either interval problem let $H$ be any bipartite portion graph, with isolated indices allowed. Retain the prescribed host edges on $CF$, no others on that cut, and permit arbitrary deletions on all auxiliary cuts. For fixed portions every admissible completion satisfies
\begin{align*}
 \Delta\le{}&-\frac{12487}{344263}m_{CF}
 -\frac{7}{1000}(m_{DC}+m_{DF})\\
 &-\frac{208m_{EC}+102m_{ED}+318m_{EF}}{1000}
 +O(N^2\epsilon_N),
\end{align*}
omitting the even terms on odd labels. The coefficient on $m_{CF}$ is best possible uniformly over fixed portions. With shortest relative length $\ell$ and at most $\delta N^2$ further deletions of prescribed $CF$ edges, the same bound holds for growing partitions with error $O(N^2(\epsilon_N+\delta)/\ell^2)$ and actual missing counts.
\end{theorem}
\begin{proof}
Use the sampled copies from Theorem~\ref{thm:k5-unprotected}. First remove the small surplus in the second source normalization. With $R_0=A_I/B_I$ and $\lambda_0$ as there, set
\[
 \rho=\frac{1-R_0}{\lambda_0-R_0},\qquad
 \beta'=\alpha+\rho(\beta-\alpha).
\]
Since $R_0<1\le\lambda_0$, we have $\alpha\le\beta'\le\beta\le2\alpha$. The scaled row sums of $\alpha,\beta'$ are exactly $A_I,B_I$ because $R_0+\rho(\lambda_0-R_0)=1$.

Outside the exceptional samples with a large-prime conflict or further $CF$ deletion, suppose first that the auxiliary pair is present or there is just one auxiliary. Mark copies available when adjacent to all auxiliaries. In the full problem mark a left copy exempt if it misses the even auxiliary; in the odd problem use no exemptions. Choose precisely the ordered portion pairs whose two used labels form a present source edge. They have score one as in Theorem~\ref{thm:k5-unprotected}. For the additional restriction in Lemma~\ref{lem:k5-rectangle}, four present crossing pairs would complete the two source edges to a four-clique. In the full problem the even auxiliary sees all four vertices by availability and nonexemption, giving a forbidden five-clique. Thus the lemma applies with $\alpha,\beta'$.

Charge the unavailable left copies at most $\alpha$ per missing $DC$ incidence and $\beta'$ per missing $E'C$ incidence, since the exemption surcharge is $\beta'-\alpha$. Right incidences cost $\beta'$ each. If the auxiliary pair is absent, pay $\alpha+\beta'\le2\beta$ on that pair instead. Averaging restores the source and auxiliary marginals as in Theorem~\ref{thm:k5-unprotected}. The $DC,DF,EF$ ratios are at most $993,993,682$ thousandths by Theorem~\ref{thm:k5-joint-charge}. The $E'C$ ratio is at most $792/1000$ by the raised comparison in Theorem~\ref{thm:k5-residual-cross-saturation}, and the $E'D$ ratio is at most $898/1000$ by doubling the original bound. These comparisons use $\beta'\le\beta$.

The remaining charge sums to $2B_I t$, which equals $m_{CF}/k_0$ up to the counting error, where $k_0=344263/331776$. Subtracting all missing counts proves the estimate. The exceptional-sample and marginal bounds of Corollary~\ref{cor:k5-unprotected-growing} give the stated uniform error. The sharpness family of Theorem~\ref{thm:k5-arbitrary-portions} has all auxiliary cuts intact and therefore also proves sharpness here.
\end{proof}

It follows that the canonical coefficient and edit stability hold for sequences of these portion graphs whenever $(\epsilon_N+\delta)/\ell^2=o(1)$: the canonical cut belongs to the class, and asymptotic attainment forces $m=o(N^2)$ and then $g_C+g_F=o(N^2)$. The restriction on the $CF$ graph is still substantive. In particular the error estimate does not permit a partition into single labels.

The supplementary verifier \texttt{verify\_k5\_rectangles.py} tests the two endpoint inequalities on small weighted portion graphs, including exemptions, and checks the exact source normalization.

\begin{theorem}[Multilevel weighted sampling and an improved five-clique-free bound]\label{thm:k5-multilevel-bound}
The five-clique-free limiting coefficients satisfy
\[
 \frac{38623373}{13934592\pi^2}
 \le l_4\le f_4\le\frac{277732123803}{10^{11}\pi^2}.
\]
The improved upper bound uses a rational certificate combining weighted clique inequalities at the prime cutoffs $17,19,23$.
\end{theorem}
\begin{proof}
Use the fine prime set $\mathcal P=\{2,3,5,7,11,13,17,19,23\}$ and its initial segments $\mathcal P_h$ of sizes $h=7,8,9$. Let $\mathcal D_h$ be the unordered compatible type pairs, including $(0,0)$. Write $W^{(h)}_{st}$ for the edge coefficient from Theorem~\ref{thm:interval-k4-exact}, formed over $\mathcal P_h$, and $x_{st}^{(h)}$ for the corresponding edge proportion of a spanning $K_5$-free subgraph of the true host among truncated compatible edges. Denote restriction of a fine unordered pair $u,v$ to $\mathcal P_h$ by $\rho_h(u,v)$. The fine coefficient masses sum to their coarse mass under this restriction, since the conditional compatible-pair law is a product and restriction forgets independent coordinates. Uniform relative type counting gives
\[
 x_{st}^{(h)}
 =\sum_{\rho_h(u,v)=(s,t)}
       \frac{W^{(9)}_{uv}}{W^{(h)}_{st}}x^{(9)}_{uv}
       +O(P_y/N),
 \qquad y=(\log N)/2 .
\]
This includes the empty--empty pair: the factor $2$ for distinct unordered types in $W$ is precisely the aggregation of the two ordered orientations. Terms from coincident interval vertices contribute $O(P_y/N)$ for fixed small-prime types. This relation allows inequalities at different cutoffs to act on the same fine variables, without separately expanding each sampled clique.

For each row $j$ of the certificate let $h_j\in\{7,8,9\}$ be its level, $d_j$ its number of unit-weight zero slots, $t_i$ its disjoint nonempty codes, $b_i>0$ their integer weights, and $m_j$ its positive integer multiplier divided by $10^{15}$. The row uses at most $20,24,30$ slots at levels $7,8,9$ respectively, as permitted by Lemma~\ref{lem:weighted-clique-sampling}. Let $a^{(j)}_{st}$ be the coefficients from Theorem~\ref{thm:interval-k5-bracket}, with $L_j$ an upper bound on the weighted four-part Tur\'an value. With $z_{uv}=1-x^{(9)}_{uv}\in[0,1]$, the row gives
\[
 \sum_{uv\in\mathcal D_9} a^{(j)}_{\rho_{h_j}(u,v)}
 \frac{W^{(9)}_{uv}}{W^{(h_j)}_{\rho_{h_j}(u,v)}}z_{uv}
 \ge\sum_{st\in\mathcal D_{h_j}} a^{(j)}_{st}-L_j-O(P_y/N).
\]
Define
\[
 B_{uv}=W^{(9)}_{uv}\sum_j
 \frac{m_j a^{(j)}_{\rho_{h_j}(u,v)}}{W^{(h_j)}_{\rho_{h_j}(u,v)}}.
\]
Using $0\le z_{uv}\le1$ and summing the rows proves the valid loss bound
\[
 \sum_{uv}W^{(9)}_{uv}z_{uv}
 \ge \sum_j m_j\Bigl(\sum_{st}a^{(j)}_{st}-L_j\Bigr)
       -\sum_{uv}\max(0,B_{uv}-W^{(9)}_{uv})-O(P_y/N).
\]
Thus a certificate need not obey all coefficient comparisons exactly; their positive excess is charged explicitly.

The supplied rational data \texttt{k5\_multilevel\_certificate160.json} has 1208 rows (2 at level 7, 841 at level 8, and 365 at level 9). The independent standard-library verifier \texttt{verify\_k5\_multilevel160.py} checks all disjointness and slot-count conditions, and each $L_j$ by distributing the special weights among four unordered bins, followed by distributing the unit slots one at a time to a least-loaded bin. The latter step minimizes the final sum of squared loads for fixed initial loads, by the elementary exchange of a unit from a larger to a smaller load whenever that reduces the sum of squares. The dynamic program enumerates all possible initial load tuples up to permutation. The verifier computes with exact rational arithmetic over all 9842 fine pairs and establishes that the loss expression excluding the error is
\[
 \frac{15151062964846689203}{68040000000000000000}
 \ge 3-\frac{277732123803}{10^{11}} .
\]
Finally the total fine edge coefficient is $3$ and the truncation/counting error after division by $N^2$ tends uniformly to zero. Subtraction and passage to the limit yield the upper bound, while the earlier four-part construction gives the lower bound.
\end{proof}

Numerically the improved interval is $0.2808382\ldots\le l_4\le f_4\le0.2814015\ldots$. Theorem~\ref{thm:k5-sequential-exact} rules out a larger lower coefficient anywhere in the sequential prime-cut family, and Theorem~\ref{thm:residual-turan-exact} rules out any improvement by arbitrary residual bipartitions or triangle-free graphs with the first two parts fixed; Corollary~\ref{cor:k5-saturated-prime-cuts} treats all subgraphs with asymptotically saturated initial prime cuts. Corollary~\ref{cor:k5-initial-localization} further excludes improvement under a fixed positive missing-edge allowance on the two initial prime cuts.

\begin{proposition}[An obstruction to global localization by the existing multilevel rows]\label{prop:k5-multilevel-localization-obstruction}
Consider only the $1208$ row inequalities in the proof of Theorem~\ref{thm:k5-multilevel-bound}, without their vanishing error terms, on the fine variables $0\le z_{st}\le1$. Impose in addition the candidate lower edge-density threshold, namely
\[
 \sum_{s,t}W^{(9)}_{st}z_{st}\le3-\frac{38623373}{13934592}.
\]
This relaxation admits a rational feasible point with $z_{st}=0$ for every compatible pair in the same canonical part. Its total loss and its loss between the three initial classes $E,D,R$ are respectively
\[
 \frac{15868796112647}{69672960000000},
 \qquad
 \frac{1215020171513}{23224320000000}.
\]
Thus these rows alone do not even force any missing mass inside the proposed four parts, or asymptotically saturated initial prime cuts. The point is a fractional obstruction, not a graph construction.
\end{proposition}
\begin{proof}
Encode types by the first nine prime bits and let $c(s)\in\{0,1,2,3\}$ denote their canonical color, in the order $E,D,C,F$. Put $z_{st}=0$ for same-color pairs. For the remaining pairs the supplementary file \texttt{k5\_localization\_obstruction278.json} gives $z_{st}$ as an integer multiple of $10^{-6}$ indexed by the unordered pair
\[
 \big\{(c(s),s\bmod128),(c(t),t\bmod128)\big\}.
\]
There are $1100$ occurring group keys, all supplied. The independent verifier \texttt{verify\_k5\_\allowbreak localization278.py} evaluates both masses by the exact prime-product coefficients. To test each old row, aggregate the fine loss weights $W^{(9)}_{st}z_{st}$ by restriction to that row's level, divide by the appropriate coarse coefficient $W^{(h)}$, and substitute these coarse missing proportions into the original weighted clique inequality. All $1208$ comparisons hold, with minimum unscaled row slack $7171/12000000>0$. The computed total loss above is smaller than the candidate loss $3180403/13934592$ by $11072962451/23224320000000>0$; all proportions lie in $[0,1]$. These are rational checks involving no optimization solver.

The profile has full internal edge proportions, including the empty--empty proportion. Hence it cannot be treated as an actual five-clique-free graph, for instance the direct unweighted clique inequality on $30$ empty slots rules it out. This explains why strengthened constraints or a further structural theorem are required to deduce global localization from the old upper certificate.
\end{proof}

\begin{corollary}[A finite saturation target for the five-clique-free extremum]\label{cor:k5-color-coupled-target}
At cutoff $y=23$, the normalized finite bracket of Theorem~\ref{thm:color-coupled-turan} satisfies
\[
 0\le f_4-\frac{6F_4(23)}{\pi^2J_{23}}
 \le\frac{11}{2240\pi^2},
 \qquad
 0\le l_4-\frac{6L_4(23)}{\pi^2J_{23}}
 \le\frac{11}{2240\pi^2}.
\]
In particular, the candidate equality with the sequential four-part coefficient is implied by the single finite upper-certificate target
\begin{equation}\label{eq:k5-saturation-target}
 U_4(23)\le\frac{1423812022272}{5027316024731}.
\end{equation}
This optimization has the $511$ nonempty divisibility types and at most four empty classes with weights that are integer multiples of $u/21$. Edges between empty classes have their weight products multiplied by $21/20$.
\end{corollary}
\begin{proof}
For the first nine primes, $q=29$, $d=21$ and $h=4$. Inserting
\[
 u=\frac{110592}{676039},\qquad
 J_{23}=\frac{440301256704}{718188003533}
\]
into \eqref{eq:color-coupled-gap} gives the two width bounds. The cut of Theorem~\ref{thm:interval-k5-bracket} is determined by these types, with the empty type entirely in one color. Its normalized coefficient is $38623373/(13934592\pi^2)$, and its finite unnormalized objective is
\[
 \frac{J_{23}}6\frac{38623373}{13934592}
 =\frac{1423812022272}{5027316024731}.
\]
The new upper bound with $U_4(23)$, if \eqref{eq:k5-saturation-target} holds, matches this lower coefficient for both $f_4$ and $l_4$.
\end{proof}
The normalized bracket here has width at most $0.00049756\ldots$. Its center depends on the finite optimizers. The following obstruction shows that the sufficient target \eqref{eq:k5-saturation-target} is not attainable for this particular relaxation.

\begin{proposition}[A strict obstruction to the cutoff-$23$ saturation target]\label{prop:k5-finite-obstruction}
Let $u_R=331776/676039$ be the residual empty-type mass on the primes $S=\{5,7,11,13,17,19,23\}$. Then
\[
 U_4(23)\ge V_4(23)\ge\frac{1423812022272}{5027316024731}
 +\frac{u_R}{9}\left(\frac{23u_R}{11}-1\right)
                  \left(\frac1{21}-\frac1{23}\right).
\]
The last summand is strictly positive. Thus the sufficient upper-certificate target at this cutoff is false, even with a four-colorability constraint.
\end{proposition}
\begin{proof}
In the full color-coupled sample there are $d=21$ empty slots. Keep the first two canonical parts, move exactly one empty slot from the fourth part to the third, and move the residual singleton type $\{23\}$ from the third to the fourth. This defines a permissible four-part cut. In the conditional residual law the empty mass moved is $x=u_R/d$, the singleton mass is $u_R/22$, and its compatible mass is $22/23$. Formula~\eqref{eq:residual-cut-gain} with $z=1$ and $F=\{\{23\}\}$ gives gain
\[
 -x(1-u_R)+\frac d{d-1}x(u_R-x)
 +\frac{u_R}{22}\left(\frac{22}{23}-2u_R+2x\right)
 =u_R\left(\frac{23u_R}{11}-1\right)
        \left(\frac1d-\frac1{23}\right).
\]
All mixed edges to the two initial parts retain their original weight, so multiplication by the squared residual density $1/9$ gives the full gain relative to the canonical finite objective. It is positive because $u_R>11/23$ and $d<23$.
\end{proof}
This obstruction applies to the finite upper relaxation at cutoff $23$. The local saturation in Theorem~\ref{thm:k5-full-local-saturation} controls the actual type-product graph rather than this tilted sample.

\subsection{The exact four-colorable coefficient}

The obstruction in Proposition~\ref{prop:k5-finite-obstruction} disappears for the four-colorable problem when the cutoff is raised to $31$. We use a weighted certificate that simultaneously controls the distance from the canonical cut. Here and below distance counts edges in the symmetric difference.

\begin{theorem}[Four-colorable extremum and linear stability]\label{thm:exact-four-cut}
Let $C_I^{(4)}$ be the canonical cut separating $E,D,C,F$. Then
\[
 \boxed{\displaystyle l_4=\frac{38623373}{13934592\pi^2}} .
\]
Uniformly over intervals of length $N$, every four-colorable subgraph $G$ of $H_I$ satisfies
\begin{equation}\label{eq:exact-four-cut}
 |E(G)\mathbin{\triangle}E(C_I^{(4)})|
 \le 1000\big(e(C_I^{(4)})-e(G)\big)+O(N^2\epsilon_N).
\end{equation}
In particular the same limiting coefficient holds for the maximum edge counts of four-colorable uniformly prime graphs, both with and without connectivity.
\end{theorem}

We give the finite inequality and its certificate before the proof. Let $P$ be the product of the first eleven primes, through $31$. Encode subsets by bits in increasing prime order, with bit zero for $2$. For a mask $s$ put
\[
 W_s=\prod_{p\le31,\ p\notin s}(p-1),\qquad
 P=200560490130,\qquad W_0=30656102400 .
\]
Use one vertex for each nonempty mask and $27$ separate vertices of mask zero. The latter number is $37+1-11$ as in Theorem~\ref{thm:color-coupled-turan}. Permit distinct vertices to be adjacent precisely when their masks are disjoint. Give a permitted pair the integer weight
\[
 b_{st}=\begin{cases}
 702W_sW_t & s,t\ne0,\\
 26W_sW_0 & s\ne0,\ t=0\quad\text{(or symmetrically)},\\
 W_0^2 &s=t=0.
 \end{cases}
\]
These are the sample weights multiplied by $702P^2$, since $702=27\cdot26$ and the empty-pair multiplier is $27/26$. Write $b(B)$ for total weight on an edge set $B$. Let $B_0$ be the cut obtained by coloring first the masks containing $2$, then the remaining masks containing $3$, then the remaining masks meeting $\{5,7,11,13,17,19,23\}$, then all others. In particular $29$ and $31$ affect compatibility but do not change the canonical colors.

\begin{lemma}[Integer four-cut certificate at $31$]\label{lem:four-cut-31}
Every four-part cut $B$ of the sample satisfies
\[
 b(B\mathbin{\triangle}B_0)\le1000\big(b(B_0)-b(B)\big).
\]
\end{lemma}
\begin{proof}
Multiply the weights on $B_0$ by $999$ and those outside $B_0$ by $1001$. For a cut losing ordinary weight $u$ from $B_0$ and gaining weight $v$ outside, the required assertion is $999u\ge1001v$. Equivalently the modified monochromatic weight is minimized by the canonical coloring. Its ordinary monochromatic weight is
\[
 T=657063643670107914240000 .
\]
This can be computed by summing $b_{st}$ over permitted pairs of equal canonical color. The target lower bound on modified monochromatic weight is $1001T$.

Here is the finite proof by branching, including the leaf test. The files \texttt{cut31.tree} and \texttt{check\_cut31.cpp} in \texttt{anc/extremal} give the certificate and its integer checker. The separate program \texttt{cut31.cpp} generates the tree. First prescribe the four empty-slot color counts $a_1\le a_2\le a_3\le a_4$ summing to $27$, including zeros. This gives $225$ cases by looping over the first three counts in lexicographic order. The empty slots are interchangeable. Their initial cost is $1001 W_0^2\sum_i\binom{a_i}{2}$.

At any node let $D$ be the cost among already colored vertices and $c_s(i)$ the cost of coloring a remaining vertex $s$ with color $i$ against the already colored vertices. Use modified weights throughout. Let $i_s$ be the least minimizing color, $m_s=c_s(i_s)$, and
\[
 g_s=\min_{i\ne i_s}c_s(i)-m_s.
\]
For every permitted uncolored pair $st$ with $i_s=i_t$ one may allocate an amount $p_{st}$ between zero and its modified weight, subject to total allocation at each $s$ at most $g_s$. A valid lower bound at the node is
\begin{equation}\label{eq:cut31-leaf}
 D+\sum_s m_s+\sum_{st}p_{st}.
\end{equation}
Indeed, if both endpoints retain their minimizing colors the pair pays its allocation directly. Otherwise assign the allocation to one endpoint changing color. All charges to that endpoint are covered by its increase of cost against the already colored vertices. These two sources of payment count disjoint sets of edges.

The checker begins with nonempty masks ordered by decreasing $W_s$, breaking ties by increasing code. At a branch it swaps the indicated mask to the front of the uncolored suffix, restoring the order on return. At a leaf it visits the suffix in order and, for each vertex, visits compatible later neighbors in increasing mask code. When the minimizing colors coincide it takes the minimum of the modified edge weight and the two remaining budgets. It accepts the leaf only when \eqref{eq:cut31-leaf} reaches $1001T$, possibly before all terms have been processed.

The tree is encoded in preorder with zero for a leaf and the mask code for a branch. For each branch the checker processes colors in increasing order. Among colors with the same empty count and no assigned nonempty vertex it need only use the first, since permuting these colors preserves all costs and previous choices. It verifies the availability of every branch vertex, all required children and exhaustion of the file. The verification totals are
\[
 \begin{array}{c|r}
 \text{roots}&225\\
 \text{nodes including leaves}&132616\\
 \text{leaves}&99440\\
 \text{maximum branching depth}&81
 \end{array}
\]
All leaves pass. The checker factors $W_s$ out of the four costs stored for vertex $s$; the remaining prices are bounded by $1001\cdot702P$. Products and totals use signed 128-bit integers. Even the total modified edge weight is bounded by $1001\cdot702P^2$, and the coefficient cross-products below are less than $2^{112}$. This establishes the modified minimum and hence the stated inequality.
\end{proof}

\begin{proof}[Proof of Theorem~\ref{thm:exact-four-cut}]
Put $Q=\prod_{p\le31}(p^2-1)=P^2J_{31}$. The ordinary weight of the whole sample is $351Q$, by the compatible-pair product law with the empty-pair correction. Thus
\[
 \frac{6(351Q-T)}{702Q}=\frac{38623373}{13934592}.
\]
The canonical coloring gives the lower bound by Theorem~\ref{thm:interval-k5-bracket}. Lemma~\ref{lem:four-cut-31} gives the matching upper bound by Theorem~\ref{thm:color-coupled-turan}, since a four-colorable sample graph is contained in its full cut.

For the quantitative assertion, extend a proper coloring of $G$ to the whole interval and take all crossing edges of the truncated host at $Y=(\log N)/2$. Apply the finite lemma to the colors of the sampled labels. For each permissible pair the color coupling gives the uniform compatible-pair law up to relative error $O(P_Y/N)$ by the type counts in Theorem~\ref{thm:color-coupled-turan}. This applies also to disagreement with the canonical cut because the canonical colors are fixed by the masks. Diagonal label choices affect the comparison by $O(P_Y/N)$. Hence multiplying expected integer weights by $N^2 J_{31,Y}/(702P^2)$, where $J_{31,Y}=\prod_{31<p\le Y}(1-p^{-2})$, gives the corresponding interval counts up to $O(P_YN)$. Deleting conflicts above $Y$ costs $O(N^2\epsilon_N)$. Finally removing an edge from the full host cut increases distance by at most one and increases the right side of \eqref{eq:exact-four-cut} by $1000$. This proves the inequality for $G$. The uniformly prime conclusions follow from Theorem~\ref{thm:upg-density-transfer}.
\end{proof}

\begin{corollary}[Separation from four-colorability]\label{cor:k5-far-four}
Write $b_4(G)$ for the minimum number of edges whose deletion makes $G$ four-colorable. There exist absolute $\gamma,c>0$ such that any spanning $K_5$-free $G\subseteq H_I$ with $b_4(G)\le\gamma N^2$ satisfies
\[
 e(G)\le e(C_I^{(4)})-c\,|E(G)\mathbin{\triangle}E(C_I^{(4)})|
       +O(N^2\epsilon_N).
\]
In particular any sequence with a fixed positive quadratic excess must require at least $\gamma N^2$ deletions to become four-colorable, independently of the size of that fixed excess.
\end{corollary}
\begin{proof}
Let $d$ denote the displayed distance, $b=b_4(G)$ and $D=e(C_I^{(4)})-e(G)$. Applying \eqref{eq:exact-four-cut} after $b$ deletions gives
$d\le1000D+1001b+O(N^2\epsilon_N)$.
Take $\delta$ from Corollary~\ref{cor:k5-local-interval} and $\gamma=\delta/2002$. If $d\ge\delta N^2$ then $D\ge d/2000-O(N^2\epsilon_N)$. Otherwise the missing canonical edges number at most $d$, and the same corollary bounds their number below by $d/2-O(N^2\epsilon_N)$ and gives the required deficit.
\end{proof}

The four-color certificate applies only to four-colorable samples.
\subsection{A narrower interval for the five-clique-free coefficient}
\begin{theorem}[An unrestricted upper bound]\label{thm:full350}
For arbitrary $K_5$-free subgraphs one has
\[
 \frac{38623373}{13934592\pi^2}=l_4\le f_4\le
 \frac{277666235787}{10^{11}\pi^2}.
\]
\end{theorem}
\begin{proof}
The lower endpoint follows from Theorem~\ref{thm:exact-four-cut}.
For the upper endpoint use the weighted clique inequalities of Lemma~\ref{lem:weighted-clique-sampling} with four parts. We retain the fine pair masses and the restriction map of Theorem~\ref{thm:k5-multilevel-bound}, replacing the family of sampled cliques and their multipliers. The data in \texttt{k5\_bound350.json} consist of 1296 rows with multipliers in units of $10^{-18}$. Each row specifies disjoint nonempty types, their integer weights, and the number of empty slots of weight one. The slot limit at each level is one more than the next prime.

For clarity, start at $(0,0,0,0)$ and process every weight, including all the units, by adding it to each possible coordinate in turn and sorting the resulting tuple. Retain every distinct successor of every current tuple. By induction these are precisely the attainable part loads up to permutation. For row $j$ let $b$ run over its slot weights with multiplicity. The minimum weight lost on the sampled clique is
\[
 D_j=\min_{u\ {\rm attainable}}\sum_{i=1}^4\binom{u_i}{2}
       -\sum_b\binom b2.
\]
Indeed, the subtraction removes pairs belonging to a single slot. With $m_j$ the multipliers and $B_{uv}$ the aggregate coefficients defined as in Theorem~\ref{thm:k5-multilevel-bound}, exact summation gives
\begin{align*}
 \sum_j m_jD_j&=\frac{223341697580109783}{1000000000000000000},\\
 \sum_{uv}\max\{0,B_{uv}-W^{(9)}_{uv}\}&=\frac{55186482261161021}{13608000000000000000000}.
\end{align*}
The verifier \texttt{verify\_bound350.py} evaluates these identities by the load recursion and direct restriction of all $9842$ unordered compatible fine pairs. Each missing proportion is at most one, so subtracting the second sum from the first gives a lower bound on the limiting loss in units of $1/\pi^2$. Subtracting this loss from $3$ gives at most $277666235787/10^{11}$. No coloring assumption on the original graph enters the clique inequalities.
\end{proof}

The ratio of the new interval width to the width in Theorem~\ref{thm:k5-multilevel-bound} is
\[
 \frac{13934592\cdot 277666235787-10^{11}\cdot38623373}
 {13934592\cdot277732123803-10^{11}\cdot38623373}
 < 0.8815.
\]

\subsection{A test on the singleton types and a refined upper bound}

Use the nine primes through $23$. A type is the subset of these primes dividing a label. The singleton types belong to $E,D,C$ according as their prime is $2$, $3$, or in $S=\{5,7,11,13,17,19,23\}$. The empty type is precisely $F$. For $G\subseteq H_I$ record the proportion of host edges on which $G$ disagrees with the canonical cut $C_I^{(4)}$. Thus for the class pairs $CC,FF$ this is a retained proportion, and on the six other pairs it is a missing proportion. Write $r_{AB}$ for this proportion on all host edges of class pair $AB$ and $\widehat r_{AB}$ for its unweighted mean over the following type pairs: use just the singleton types in $E,D,C$ and the empty type in $F$, taking distinct singletons for $CC$ and the empty pair for $FF$. In particular $\widehat r_{FF}=r_{FF}$. All denominators are positive for sufficiently large $N$ by the compatible-pair counts.

Define
\[
 L(v)=27v_{CC}+36v_{FF}-72(v_{CF}+v_{DF}+v_{EF})
                  -64(v_{CD}+v_{CE}+v_{DE}).
\]
\begin{theorem}[A signed test for arithmetic variation]\label{thm:singleton351}
Uniformly for spanning $K_5$-free $G\subseteq H_I$, put
$\Delta=e(G)-e(C_I^{(4)})$ and $d=|E(G)\triangle E(C_I^{(4)})|$. Then
\[
 L(\widehat r)\le O(\epsilon_N),\qquad
 \frac{\pi^2}{N^2}\left(\Delta+\frac{d}{1500}\right)
 \le \frac{91}{25000}\bigl(L(r)-L(\widehat r)\bigr)+O(\epsilon_N),
 \qquad \epsilon_N=\frac1{\log N\log\log N}.
\]
\end{theorem}
\begin{proof}
Take eighteen slots in Lemma~\ref{lem:weighted-clique-sampling}. Give the singletons $2,3$ weight eight each. Among the seven other singletons give one weight two and the rest weight one. Take nine empty slots of weight one. The next prime is $29$, so the slot count is admissible. The canonical parts have loads $8,8,8,9$. As these are balanced integers, they minimize the sum of squares of the four loads, hence maximize the weighted four-part cut. The potential gains inside $C,F$ have total weights $(8^2-4-6)/2=27$ and $\binom92=36$, respectively. The cross weights are products of the corresponding loads. Average over the seven choices of doubled singleton. By permutation symmetry the resulting coefficients are constant within each indicated type-pair family. Subtracting the canonical cut gives the first assertion. Here the lemma uses truncated host proportions. Replacing them by true host proportions costs $O(\epsilon_N)$ since there are finitely many fixed pairs, each of positive limiting mass, and the total large-prime loss is $O(N^2\epsilon_N)$.

Write $W_{AB}$ for the host edge coefficient in units of $1/\pi^2$, and $c_{AB}$ for the coefficient in $L$. The compatible-pair product law gives
\[
\begin{array}{c|rrrr}
 AB&CC&FF&CF&CD\\ \hline
 W_{AB}&1355635/13934592&11/84&3786893/13934592&928309/3981312\\[2pt]
 AB&CE&DE&DF&EF\\ \hline
 W_{AB}&928309/1327104&1/2&1062347/3981312&1062347/1327104
\end{array}
\]
Indeed, sum $3(2-\mathbf1_{s=t})\prod_{p\le23,\,p\notin s\cup t}(p-1)/\prod_{p\le23}(p+1)$ over unordered disjoint types in the specified class pair. With $\sigma_{AB}=\operatorname{sgn}(c_{AB})$ direct comparison gives
\[
 (\sigma_{AB}+1/1500) W_{AB}\le (91/25000)c_{AB}
\]
in every column. Multiply by $r_{AB}\ge0$ and sum. The left side is $\pi^2(\Delta+d/1500)/N^2+O(\epsilon_N)$ by the same counts. The first assertion permits subtraction of $(91/25000)L(\widehat r)$ on the right at the stated error cost.
\end{proof}

\begin{corollary}[A sufficient condition and a necessary discrepancy]\label{cor:bias351}
If $L(r)\le L(\widehat r)+o(1)$, then $\Delta\le-d/1500+o(N^2)$. This includes the case in which each class pair has asymptotically constant edge proportions over its compatible type pairs. Conversely, for any sequence with $\liminf\Delta/N^2>0$,
\[
 \liminf \bigl(L(r)-L(\widehat r)\bigr)
 \ge \frac{25000\pi^2\gamma}{91\cdot1500},
\]
where $\gamma$ is the absolute constant of Corollary~\ref{cor:k5-far-four}.
\end{corollary}
\begin{proof}
The first conclusion is immediate. For the second, deleting the retained internal edges leaves a four-colorable graph, so $d\ge b_4(G)$. The separation corollary gives $d\ge\gamma N^2$ eventually. Apply Theorem~\ref{thm:singleton351}.
\end{proof}

\begin{theorem}[Refined unrestricted interval]\label{thm:bound351}
\[
 \frac{38623373}{13934592\pi^2}=l_4\le f_4\le
 \frac{277647527928}{10^{11}\pi^2}.
\]
\end{theorem}
\begin{proof}
Use the aggregation in Theorem~\ref{thm:full350} with the replacement certificate \texttt{k5\_bound351.json}. There are $457$ rows at cutoff $19$ and $1173$ at cutoff $23$, with multipliers in units of $10^{-18}$. Using the same definitions of $m_j,D_j,B_{uv}$, the load enumeration and restriction to fine pairs give
\begin{align*}
 \sum_j m_jD_j&=\frac{13970371837700141}{62500000000000000},\\
 \sum_{uv}\max(0,B_{uv}-W^{(9)}_{uv})&=\frac{149284228027513}{121500000000000000000}.
\end{align*}
The program \texttt{verify\_bound351.py} checks both identities. Subtracting the first quantity from three and adding the second gives
\[
 \frac{337341746431738953409}{121500000000000000000}
 < \frac{277647527928}{10^{11}}.
\]
The lower endpoint is Theorem~\ref{thm:exact-four-cut}. This upper bound uses no condition on the singleton proportions.
\end{proof}

\subsection{Residual triangles and common neighborhoods}

Let $R=\{n\in I:(n,6)=1\}$, let $T_R(G)$ count unordered triangles in $G[R]$, and retain $\Delta=e(G)-e(C_I^{(4)})$, $d=|E(G)\triangle E(C_I^{(4)})|$ and $\epsilon_N=1/(\log N\log\log N)$.

\begin{lemma}[Stability with a residual triangle error]\label{lem:res352}
For every $J\subseteq H_I[R]$ on the residual labels,
\[
 d_\triangle(J,C_R)\ll (e(C_R)-e(J))_+
      +N^2\left(\epsilon_N+\sqrt{T_R(J)/N^3}\right).
\]
\end{lemma}
\begin{proof}
Consider both finite samples used in the proof of Theorem~\ref{thm:k5-residual-global-stability}, including the second sample with $28$ empty slots. For each triple capable of forming a triangle the three tail colors are distinct. At a prime $23<p\le Y=(\log N)/2$, the probability of no occupation is $(p-2)/(p+1)$, and that of each specified single occupation is $1/(p+1)$. Relative to the independent divisibility law of three labels the second moment of the likelihood ratio at this prime is
\[
 \frac{p^3(p-2)^2}{(p+1)^2(p-1)^3}
 +\frac{3p^3}{(p+1)^2(p-1)^2}
 =1+O(p^{-2}).
\]
Indeed, multiple occupations have likelihood ratio zero. Independence across primes bounds the product of these second moments absolutely. The prescribed types through $23$ cost only a fixed factor. For actual independent uniform labels in $I$, every full type probability is its product probability times $1+O(P_Y/N)$, where $P_Y=\prod_{p\le Y}p$. Conditional on the types, the three sampled labels are independent uniform draws within them. Thus the same second moment is bounded for the likelihood ratio on ordered label triples, uniformly in the interval.

By Cauchy--Schwarz the probability of a triangle on this triple is at most a constant times $\sqrt{6T_R(J)/N^3}$. Summing over the fixed number of triples gives the required probability bound in both samples. To detail the stability implication, put
\[
 h=(e(C_R)-e(J))_+/N^2+\epsilon_N+\sqrt{T_R(J)/N^3}.
\]
The first sample has expected weight at least $u(1-u)-O(h)$ by \eqref{eq:residual-sample-transfer}. Its weight is bounded, and the finite gap below the two maximizers in Lemma~\ref{lem:k5-two-residual-optimizers} shows that their combined probability is $1-O(h)$. If the second pattern has probability $\theta$, exchangeability of the empty slots gives the four pair estimates in the proof of Theorem~\ref{thm:k5-residual-global-stability} with error $O(h)$. In the second sample the weighted triangle-free bound $28^2$ holds outside an event of probability $O(h)$. Substituting the four estimates gives $28^2+5\theta/23\le28^2+O(h)$. Hence $\theta=O(h)$, and summing the pair disagreements gives $d_\triangle(J,C_R)=O(hN^2)$.
\end{proof}

\begin{theorem}[A global triangle bound and a common neighborhood test]\label{thm:global352}
There are absolute $c,C,\eta>0$ such that every spanning $K_5$-free $G\subseteq H_I$ satisfies
\[
 \Delta+c d\le C\,T_R(G)/N+O(N^2\epsilon_N).
\]
More precisely, at least one of the following holds:
\begin{enumerate}
\item $\Delta+c d\le O(N^2\epsilon_N)$;
\item $T_R(G)\ge\eta N^3$, and for every edge $xy$ of $G$,
\[
 |R\setminus(N_G(x)\cap N_G(y))|\ge 2\eta N.
\]
\end{enumerate}
The second alternative also forces at least $\eta N^2/3$ edge-disjoint residual triangles.
\end{theorem}
\begin{proof}
Write $m$ for the missing host edges between $E,D,R$ and $b=-\Delta$. Then $e(C_R)-e(G[R])=b-m$. By the lemma, with an absolute $K\ge1$,
\[
 d\le m+K\left((b-m)_++N^2\epsilon_N+N^2\sqrt{T_R(G)/N^3}\right).
\]
Also $m=b+e(G[R])-e(C_R)$. The first sample in the preceding proof has expected weight at most $u(1-u)+O(\sqrt{T_R(G)/N^3})$ by the triangle-free optimum and the bounded sample weight. The same transfer formula therefore gives
\[
 m\le b_++O\left(N^2\epsilon_N+N^2\sqrt{T_R(G)/N^3}\right).
\]
Consequently $d/N^2\ll b_+/N^2+\epsilon_N+\sqrt{T_R(G)/N^3}$.

Choose a fixed $\rho>0$ sufficiently small that if $b_+\le\rho N^2$ and $T_R(G)\le\rho^2N^3$, then $d\le\delta N^2$ for all sufficiently large $N$, with $\delta$ from Corollary~\ref{cor:k5-local-interval}. That corollary gives the first alternative since the number of missing canonical edges is at least $d/2-O(N^2\epsilon_N)$. If $b_+>\rho N^2$ the first alternative holds on decreasing $c$, since $d\le N^2/2$. Otherwise failure of the first alternative forces the stated triangle count with $\eta=\rho^2$.

The common neighborhood of an edge is triangle-free. Each residual triangle must therefore meet its complement in $R$, and each vertex lies in at most $N^2/2$ triangles. This proves the neighborhood assertion. A maximal edge-disjoint packing of $k$ residual triangles meets every residual triangle in an edge, whence $T_R(G)\le3kN$. Finally in the second alternative $\Delta+c d\le(1+c)N^2/2\le(1+c)T_R(G)/(2\eta N)$, proving the global bound.
\end{proof}

\begin{corollary}[Localization on sparse prime classes]\label{cor:rough352}
For $z_0\le z\le(\log N)/2$, put $P_z=\prod_{p\le z}p$ and
\[
 A_z=\{n\in I:(n,P_z)=2\},\qquad B_z=\{n\in I:(n,P_z)=3\}.
\]
For some absolute $z_0,\kappa>0$, the first alternative of Theorem~\ref{thm:global352} holds whenever
\[
 \frac{m(A_z,B_z)}{|A_z||B_z|}
 +\frac{m(A_z,R)}{|A_z|N}
 +\frac{m(B_z,R)}{|B_z|N}\le\kappa,
\]
where $m(U,V)$ counts missing host edges. The constants are uniform in $z$. In particular, at $z=(\log N)/2$ the three tests together involve only $O(N^2/\log\log N)$ potential pairs.
\end{corollary}
\begin{proof}
Period counting and the Mertens product estimate give $|A_z|,|B_z|\asymp N/\log z$, uniformly since $P_z\le N^{1/2+o(1)}$. On each tested pair of classes no prime through $z$ can divide both endpoints. Larger common primes account for at most $\sum_{z<p<N}(N/p+1)^2\ll N^2/z$ pairs, since a common divisor divides the nonzero difference. Thus replacing missing host edges by all nonedges increases the normalized sum by $O((\log z)^2/z)$.

Choose independent uniform $x\in A_z,y\in B_z$. The modified sum is the expectation of
\[
 \mathbf1_{xy\notin E(G)}
 +\frac{|R\setminus N_G(x)|+|R\setminus N_G(y)|}{N}.
\]
Choose $z_0$ large and $\kappa$ small so this is strictly below $\min(1,2\eta)$ in expectation. Some choice gives an edge violating the second alternative. The size estimate proves the final assertion.
\end{proof}

\begin{theorem}[A further unrestricted bound]\label{thm:bound352}
\[
 \frac{38623373}{13934592\pi^2}=l_4\le f_4\le
 \frac{277641895999}{10^{11}\pi^2}.
\]
\end{theorem}
\begin{proof}
Apply the aggregation of Theorem~\ref{thm:full350} to \texttt{k5\_bound352.json}, with $236$ rows at level eight and $1746$ at level nine. In units of $10^{-18}$ the integer multipliers give, after scaling,
\begin{align*}
 \sum_j m_jD_j&=\frac{55895294767747031}{250000000000000000},\\
 \sum_{uv}\max(0,B_{uv}-W^{(9)}_{uv})&=\frac{210259046639863}{1512000000000000000000}.
\end{align*}
The load recursion and the fine-pair computation in \texttt{verify\_bound352.py} verify these identities. Three minus the first quantity plus the second equals
\[
 \frac{33583563740029700771}{12096000000000000000}
 <\frac{277641895999}{10^{11}}.
\]
The lower bound follows from Theorem~\ref{thm:exact-four-cut}.
\end{proof}

\subsection{Charging residual triangles to missing interclass edges}

Write $E_0$ for the even labels prime to $3$ and $E_1$ for the multiples of $6$. For disjoint classes $A,B$ let $m_{AB}$ count absent host edges between them. Put
\[
 M=m_{DR}+\tfrac12m_{E_0R}+\tfrac14m_{ED}+m_{E_1R},
 \qquad m=m_{DR}+m_{ER}+m_{ED}.
\]
For $k=3,4$ set
\[
 B_k^*=\prod_{p\ge5}\frac{p^k(p+1-k)}{(p+1)(p-1)^k},
\]
where products are over primes. Both constants are positive, since the factors are positive and $1+O(p^{-2})$. Let $K_R$ count unordered copies of $K_4$ in $G[R]$. Let $S_R$ count unordered sets of four pairwise coprime residual labels inducing exactly one triangle in $G$. The latter sets may have a fourth edge.

\begin{theorem}[A four-slot charge for residual triangles]\label{thm:charge353}
Uniformly for spanning $K_5$-free $G\subseteq H_I$,
\[
 M\ge \frac{81B_3^*}{2\pi^2}\frac{T_R(G)}{N}
       +\frac{243B_4^*}{\pi^2}\frac{K_R+S_R/2}{N^2}
       -O(N^2\epsilon_N).
\]
In particular the coefficient of $T_R(G)/N$ exceeds $3.96$.
\end{theorem}
\begin{proof}
Use four residual slots and two auxiliary slots from $D,E_0$. Apply Lemma~\ref{lem:primewise-clique-coupling} for $5\le p\le Y=(\log N)/2$; six slots are possible even at $p=5$. Choose the labels independently given their full types, uniformly in the stipulated classes. Write $t$ for the number of triangles on the four residual slots. Let $a,b$ be the numbers of absent adjacencies from the $D,E_0$ slots to these four slots, and let $z$ indicate absence of the auxiliary edge. Absences here include failures of coprimality above $Y$.

The possible values of $t$ are $0,1,2,4$, since three triangles force all six edges. For $t=1,2$, at least one of the nine tested adjacencies must fail, or a triangle extends to $K_5$. For $t=4$ both auxiliary vertices must miss a neighbor. Thus
\[
 a+b+z\ge \tfrac12(t+\mathbf1_{t=1}).
\]
In a second experiment use four residual slots and one auxiliary from $E_1$. The residual law is identical by restriction of the primewise coupling. Its number of absent auxiliary adjacencies is at least $\mathbf1_{t=4}$. These inequalities hold even if some residual draws coincide, since adjacent draws must be distinct. The combined minimum charges for $t=0,1,2,4$ are respectively $0,1,1,3$. For $t=1,2$ take the auxiliary edge absent and all other tested edges present; for $t=4$ let each auxiliary miss the same one of the four vertices. This sharpness concerns the local tests only.

For each tested class pair $A,B$, put $\alpha_A=|A|/N+O(1/N)$ equal to its limiting density. In order $D,E_0,E_1,R$ these densities are $1/6,1/3,1/6,1/3$. The pair law gives absence probability
\[
 \frac{m_{AB}}{N^2\alpha_A\alpha_B J}+O(\epsilon_N),
 \qquad J=\prod_{p\ge5}(1-p^{-2})=9/\pi^2.
\]
Indeed the stipulated classes have no common prime through $3$. Counting complete periods through $Y$ gives relative error $O(P_Y/N)$, and conflicts beyond $Y$ and the product tail cost $O(\epsilon_N)$. Thus the sum of the two expected charges on the left is $8\pi^2 M/N^2+O(\epsilon_N)$. With $q$ the probability that the first three residual slots form a triangle, exchangeability gives
\[
 8\pi^2 M/N^2\ge 2q+\tfrac12\Pr(t=1)+\Pr(t=4)-O(\epsilon_N).
\]

For $k$ specified residual slots compare their law on pairwise coprime tuples to independent uniform draws in $R$. At each prime the ratio for no occupation is the corresponding factor of $B_k^*$; for a specified single occupation the ratio is larger by $(p-1)/(p+1-k)$. The empty-state factors are at most one for $k=3,4$, by direct expansion. Hence the joint likelihood ratio is at least $B_k^*(1-O(P_Y/N))$, using the complete-period counts once more. In particular
\begin{align*}
 q&\ge 162 B_3^* T_R(G)/N^3-O(\epsilon_N),\\
 \Pr(t=4)&\ge1944 B_4^* K_R/N^4-O(\epsilon_N),\\
 \Pr(t=1)&\ge1944 B_4^* S_R/N^4-O(\epsilon_N).
\end{align*}
The factors are $k!\,3^k$. Substitution proves the bound.

For the numerical comparison truncate $B_3^*$ at $200$. Each omitted factor differs from one by $(2p-1)/((p+1)(p-1)^3)<3/p^3$. The tail product is at least $1-3/(2\cdot200^2)$. The verifier \texttt{verify\_triangle353.py} checks the rational comparison using Machin's identity with alternating series bounds, and enumerates the local adjacency patterns.
\end{proof}

\begin{corollary}[A necessary residual gain]\label{cor:gain353}
Put $g=e(G[R])-e(C_R)$ and let $Q$ denote the sum of the two positive terms in Theorem~\ref{thm:charge353}. Then
\[
 \Delta\le g-Q-\tfrac12m_{E_0R}-\tfrac34m_{ED}+O(N^2\epsilon_N).
\]
In particular the candidate upper coefficient holds on any sequence with $g\le 3.96\,T_R(G)/N+o(N^2)$. Any sequence with $\liminf\Delta/N^2>0$ must have
\[
 \liminf\frac{Ng}{T_R(G)}>\frac{81B_3^*}{2\pi^2}.
\]
\end{corollary}
\begin{proof}
The canonical cut contains every host edge between $E,D,R$, so $\Delta=g-m$. Subtract $m-M$ explicitly and apply the theorem. In the last assertion Theorem~\ref{thm:global352} ensures $T_R(G)\ge\eta N^3$ eventually, while $T_R(G)\le N^3/6$. Hence the error after division tends to zero and the positive excess contributes a strictly positive lower limit.
\end{proof}

The sufficient condition on $g$ alone cannot hold for all residual graphs. Keep the full canonical $CF$ cut and add every permissible edge between the singleton types $\{5\}$ and $\{7\}$ on $S$, isolating $E\cup D$. This graph is three-colorable: split $C$ into the singleton type $\{5\}$ and the rest, and use $F$ as the third class. Here $g\gg N^2$ by the compatible-pair counts. Every triangle uses one added edge and one vertex of $F$, so
\[
 T_R(G)\le |F|g,\qquad
 |F|/N=\tfrac13\prod_{p\in S}(1-1/p)+O(1/N)<1/6
\]
for large $N$. Thus $3.96\,T_R(G)/N<0.66g$. The example loses all the initial interclass edges and does not challenge the proposed extremum. It shows why a comparison based only on the unweighted residual triangle count must retain additional information about the missing edges or the location of the triangles.

\subsection{Prime locations and overlapping residual edges}

Use the four residual slots of Theorem~\ref{thm:charge353}. Call an edge inside $C$ or $F$ a source edge and write $g_C,g_F$ for their counts, $g_+=g_C+g_F$. For $xy\in E(G[C])$ put $A(xy)=\{p\in S:p\mid xy\}$ and set
\[
 h(A)=2\prod_{p\in S\setminus A}\frac{p-2}{p-1}
          -\prod_{p\in S\setminus A}\frac{p-3}{p-1},
 \qquad h_F=1-\prod_{p\in S}\frac{p-3}{p-1}=\frac{751}{891}.
\]
In a sample with three positions of one class and one of the other, let $W$ indicate that the three majority positions induce exactly two edges. Otherwise set $W=0$. Let $H$ count incidences of a source edge with an absent mixed pair sharing an endpoint, giving each incidence weight $1/2$ in a two-against-two split and weight one otherwise. Absences include failures of coprimality. Define
\[
 \mathcal W=\frac{N^2}{12\pi^2}\mathbb E W,\qquad
 \mathcal H=\frac{N^2}{12\pi^2}\mathbb E H.
\]

\begin{theorem}[Prime-dependent compensation]\label{thm:prime354}
For every spanning $K_5$-free $G\subseteq H_I$, the weighted interclass loss $M$ of Theorem~\ref{thm:charge353} satisfies
\[
 M\ge \frac32\left(
 \sum_{xy\in E(G[C])} h(A(xy))+h_F g_F-\mathcal W-\mathcal H
 \right)-O(N^2\epsilon_N).
\]
Consequently, with $\Delta=e(G)-e(C_I^{(4)})$,
\begin{align*}
 \Delta\le {}&\tfrac32(\mathcal W+\mathcal H)-\tfrac{487}{3072}g_C
 -\tfrac{157}{594}g_F-m_{CF}\\
 &-\tfrac12 m_{E_0R}-\tfrac34m_{ED}+O(N^2\epsilon_N).
\end{align*}
\end{theorem}
\begin{proof}
Let $U$ count source edges of the sample for which at least one remaining position belongs to the opposite class. Write $t$ for the triangle count and $b(0)=0$, $b(1)=b(2)=1$, $b(4)=3$. We claim
\[
 U\le b(t)+W+H.
\]
For a monochromatic sample $U=0$. In a three-against-one split, with one majority edge, either it extends to a triangle or a missing incidence pays for it. With two majority edges $W=1$ and the same argument pays for the remaining unit. With three majority edges the majority already forms a triangle. Either all mixed pairs are present, giving $t=4$, or one absence supplies two incidences. In a balanced split with one source edge, if no triangle occurs then each opposite vertex misses at least one endpoint, supplying two half-incidences. With two source edges, each mixed absence supplies one unit. Two absences suffice, a single absence leaves a triangle, and no absence gives a complete graph. The three loss coefficients are individually necessary for this local inequality, as witnessed by a majority path with all mixed pairs present, a single majority edge blocked by one absence, and two source edges with one mixed absence, respectively.

By the two auxiliary experiments in Theorem~\ref{thm:charge353},
\[
 8\pi^2 M/N^2\ge \mathbb E b(t)-O(\epsilon_N).
\]
For a fixed pair of positions, condition on their full types and labels. At any $p\in S$ absent from both, each remaining position receives $p$ with probability $1/(p-1)$ and the two events are disjoint. Primes already present cannot occur again. Thus for a $CC$ source the conditional probability of at least one remaining $F$ is $h(A)$ by inclusion-exclusion. For an $FF$ source the conditional probability of at least one remaining $C$ is $h_F$. The draws of labels given the full types do not alter these probabilities. Each specified unordered residual host edge occurs on a given pair of positions with probability $(2\pi^2/N^2)(1+O(\epsilon_N))$ by the compatible-pair law, since $|R|/N=1/3+O(1/N)$ and the prime product from $5$ is $9/\pi^2$. Summing over the six pairs gives
\[
 \frac{N^2}{12\pi^2}\mathbb E U
 =\sum_{xy\in E(G[C])} h(A(xy))+h_F g_F+O(N^2\epsilon_N).
\]
This proves the first inequality.

Every $CC$ source has $|A|\ge2$ since its endpoints are coprime. Removing an available prime can only increase the probability of at least one empty position. Among five available primes this probability is smallest for the five smallest primes, since increasing the occupation probability at one prime can only decrease the event. Hence $h(A)\ge h(\{19,23\})=3559/4608$. Now use $\Delta=g_+-m_{CF}-m$ and $m-M=m_{E_0R}/2+3m_{ED}/4$. The program \texttt{verify\_four354.py} checks all $1024$ labeled patterns and $120$ possible prime unions.
\end{proof}

\begin{corollary}[A stability criterion for the two losses]\label{cor:loss354}
If $\mathcal W\le g_+/10$ and $\mathcal H\le 2m_{CF}/3$, then
\[
 e(G)\le e(C_I^{(4)})-\frac1{250}
 |E(G)\triangle E(C_I^{(4)})|+O(N^2\epsilon_N).
\]
The conclusion with error $o(N^2)$ holds if both hypotheses have additive errors $o(N^2)$.
\end{corollary}
\begin{proof}
The theorem gives $\Delta\le-cg_++O(N^2\epsilon_N)$ with $c=487/3072-3/20>0$. The symmetric difference has size $2g_+-\Delta$, and $c/(2+c)>1/250$.
\end{proof}

For the preceding example with singleton types $\{5\}$ and $\{7\}$, two adjacent source edges in a permissible triple would require two positions sharing the same occupied prime. This is impossible. Thus $\mathcal W=0$. All mixed host edges are retained, so $\mathcal H=O(N^2\epsilon_N)$ by the large-prime loss estimate. The theorem gives
\[
 M\ge \frac{70189}{50688}g_C-O(N^2\epsilon_N)
\]
because $h(\{5,7\})=70189/76032$. This estimate also holds for any $K_5$-free choice of edges outside $R$ with that residual graph.

\subsection{Five residual positions and a joint degree criterion}

Use five residual positions with the primewise coupling of Lemma~\ref{lem:primewise-clique-coupling} for $5\le p\le Y=(\log N)/2$, drawing the labels independently within their stipulated full types. A source edge has both endpoints in $C$ or both in $F$. Retain $g_+=g_C+g_F$ and $\Delta=e(G)-e(C_I^{(4)})$.

Define $\rho$ as follows. Expose any $j\in\{2,3,4\}$ positions, including their labels, with positive probability. Fix one exposed position and one unexposed position. Take the conditional probability that they form a source edge. Let $\rho$ be the maximum of these probabilities over all such choices. This is a degree statistic with an explicit arithmetic distribution. A prime through $Y$ above $3$ already used by an exposed position is excluded, and each remaining such prime is included independently with probability $1/(p+1-j)$ in the new position. The new label is uniform within the resulting type in $R$. This follows by conditioning the primewise law; exposing the actual labels gives no additional information about the remaining positions once the exposed types are known.

\begin{theorem}[A joint conditional degree bound]\label{thm:five355}
For every spanning $K_5$-free $G\subseteq H_I$,
\begin{align*}
 \Delta\le {}&
 -\left(\frac{7067}{3840}-1-
       \left(6+\frac{1587}{1024}\right)\rho\right)g_+
 -(1-9\rho)m_{CF}\\
 &-\frac38m_{E_0R}-m_{E_1R}-\frac34m_{ED}
 +O(N^2\epsilon_N).
\end{align*}
In particular, if $\rho\le11/100$, then
\[
 e(G)\le e(C_I^{(4)})-\frac1{250}
 |E(G)\triangle E(C_I^{(4)})|+O(N^2\epsilon_N).
\]
\end{theorem}
\begin{proof}
\emph{Auxiliary positions.}
Add a position in $D$ and a position in $A=\{x\in E_0:5\nmid x\}$. At $5$ use the six positions other than $A$, assigning the prime to each with probability $1/6$. At primes from $7$ onward use all seven positions. This preserves the five-position marginal. Write $B$ for the sum of the indicators that the residual sample contains a triangle and that it contains a four-clique. Let $a,b$ count absent adjacencies from the two auxiliary positions to the residual positions, and $z$ indicate absence of the auxiliary edge. Then $B\le a+b+z$. Indeed, a triangle requires a failure somewhere, and a four-clique requires a failure at each auxiliary position separately.

For $DR$ the limiting compatible-pair mass is $1/(2\pi^2)$. For $AR$ and $AD$ the masses are $5/(6\pi^2)$ and $5/(12\pi^2)$, respectively. Restricting $E_0$ to $A$ multiplies each former mass by $(4/5)/(1-1/25)=5/6$. At $5$ the partner of $A$ has occupation probability $1/6$ in the sample, whereas for a uniform compatible pair with $A$ this probability is $1/5$. Thus the sample density relative to the latter law is at most $(5/6)/(4/5)=25/24$. 
Consequently, with $M_5=m_{DR}+5m_{E_0R}/8+m_{ED}/4$, the complete-period counts and large-prime estimate of Theorem~\ref{thm:charge353} give
\[
 \mathbb E B\le \frac{10\pi^2}{N^2}M_5+O(\epsilon_N).
\]
Here the two coefficients involving $A$ are bounded by $5(6/5)(25/24)=25/4$ and $(12/5)(25/24)=5/2$ before division by ten, and we enlarged the missing counts from $A$ to $E_0$.

\emph{A local inequality.}
Call the sample mixed if both classes occur. For a mixed sample write $n_C,n_F$ for the two source counts and put
\[
 U=n_C+n_F,\qquad J=(n_C-1)_++(n_F-1)_+.
\]
Let $H$ count incidences between a source edge and an absent mixed pair sharing an endpoint, with weight one for a $4+1$ split and $1/2$ for a $3+2$ split. Set $U,J,H$ to zero for a monochromatic sample. We claim
\[
 U\le B+J+H.
\]
Indeed, $U-J$ counts the classes containing a source edge in a mixed sample. If just one class contributes, fix a source edge there. Unless it forms a triangle, each opposite position supplies at least one missing incidence, of total weight at least one. If both classes contribute, the split is $3+2$. Choose one source edge in each. With all four connecting pairs present there is a four-clique. With exactly one missing there is a triangle and two half-incidences. With at least two missing the incidences alone have weight at least two.

\emph{The contribution from source edges.}
Write $L=N^2/(20\pi^2)$. For a $CC$ source with occupied set $A(xy)$ as in Theorem~\ref{thm:prime354}, put $T=S\setminus A(xy)$ and $f_j(T)=\prod_{p\in T}(1-j/(p-1))$. Given this source on two positions, the probability of at least one $F$ among the remaining three is
\[
 3f_1(T)-3f_2(T)+f_3(T)\ge 7067/7680.
\]
This is inclusion-exclusion under the conditional law. As before, the minimum occurs for $T=\{5,7,11,13,17\}$. For an $FF$ source the corresponding probability is $1-f_3(S)=43327/45056$. The ten position pairs each sample a specified unordered residual host edge with probability $(2\pi^2/N^2)(1+O(\epsilon_N))$. Thus
\[
 L\mathbb E U\ge (7067/7680)g_+-O(N^2\epsilon_N).
\]

\emph{Repeated source edges.}
Bound $J$ by the number of unordered pairs of distinct source edges in the same class. Conditional on a first source edge, the six other position pairs sharing an endpoint with it have source probability at most $\rho$ each. For any of the three disjoint pairs, first expose one of its positions. Its probability of membership in the original class is at most
\[
 \max\{1-f_1(\{5,7,11,13,17\}), f_1(S)\}=529/1024.
\]
Indeed the two terms correspond to $CC$ and $FF$ respectively. Conditional on membership and the exposed label, the other position completes a source edge with probability at most $\rho$, now using $j=3$. Dividing by two for the ordering of the edges gives
\[
 L\mathbb E J\le \tfrac12(6+1587/1024)\rho g_+ +O(N^2\epsilon_N).
\]

\emph{Mixed absences.}
Fix an absent mixed position pair and designate one of the three remaining positions as the possible other endpoint of a source edge. Expose all positions except this designated one. If the other two positions outside the fixed pair have different classes, either possible source adjacency has weight $1/2$. If they have the same class, the two weights are one and $1/2$, since the designated position must match the source endpoint. Each adjacency has conditional probability at most $\rho$ by the case $j=4$. The expected contribution per designated position is therefore at most $3\rho/2$. After summing over the three choices, the ten fixed pairs, and including the large-prime error, we obtain
\[
 L\mathbb E H\le (9/2)\rho m_{CF}+O(N^2\epsilon_N).
\]
Combining the estimates gives $M_5\ge2L\mathbb E(U-J-H)-O(N^2\epsilon_N)$. Substitute into $\Delta=g_+-m_{CF}-m$ to obtain the theorem. At $\rho=11/100$ the coefficient subtracted from $g_+$ is $c=3037/307200$ and $1-9\rho=1/100$. Since the distance is $2g_+-\Delta$ and $c/(2+c)=3037/617437>1/250$, the stated stability follows.
\end{proof}

The finite checks in \texttt{verify\_five355.py} enumerate all $32768$ labeled residual patterns and all $120$ possible complements of occupied prime unions. In particular any sequence with $\liminf\Delta/N^2>0$ must eventually have $\rho>11/100$. The criterion allows both residual source classes to contribute and makes no uniformity assumption on the missing mixed pairs.

\begin{corollary}[Averaged conditional degree obstruction]\label{cor:avg355}
Let $P_j$ be the conditional probability that positions one and five form a source edge given the first $j$ labeled positions, for $j=2,3,4$. With $r=11/100$ put
\[
 \xi=\mathbb E(P_4-r)_+,\qquad c=3037/307200.
\]
Then
\begin{align*}
 \Delta+c g_++\tfrac1{100}m_{CF}
       +\tfrac38m_{E_0R}+m_{E_1R}+\tfrac34m_{ED}
 \le \frac{21}{2\pi^2}N^2\xi+O(N^2\epsilon_N).
\end{align*}
Consequently $\Pr(P_4>r)=o(1)$ suffices for the stability bound of Theorem~\ref{thm:five355} with error $o(N^2)$. If $\liminf\Delta/N^2=\lambda>0$, then
\[
 \liminf\Pr(P_4>r+\pi^2\lambda/21)\ge \pi^2\lambda/21.
\]
\end{corollary}
\begin{proof}
The tower property and conditional Jensen inequality give $\mathbb E(P_j-r)_+\le\xi$ for $j=2,3$. Exchangeability permits any fixed ordering of the positions. Thus in an expected incidence count, replacing a conditional source probability by $r$ costs at most $\xi$ per term, even after multiplication by a factor in $[0,1]$ measurable at exposure.

In the bound on $\mathbb E J$ there are ten choices of the first pair and six adjacent and three disjoint choices of the next pair, with a factor $1/2$. The extra cost is at most $45\xi$, since for a disjoint pair membership in the original class is known after the third exposure. In $\mathbb E H$ there are ten fixed pairs, three designated positions, and two possible endpoints of each fixed pair, with weights at most one. This adds at most $60\xi$. Multiplication by $2L$ gives the displayed bound. The stability assertion follows as before. For the last claim use $\xi\le s+\Pr(P_4>r+s)$ with $s=\pi^2\lambda/21$.
\end{proof}

\subsection{A one-fifth threshold from four exposed positions}

Use the five residual positions of Theorem~\ref{thm:five355}, writing $0$ for $C$ and $1$ for $F$. Expose the first four positions, with position one distinguished. Record the following five integers, in order, using only the induced graph on the exposed positions:
\begin{enumerate}
\item the class bit of the distinguished position;
\item the number of positions in $F$;
\item the number of neighbors of the distinguished position in its own class;
\item its number of neighbors across the classes;
\item the number of edges induced by all exposed positions in its class.
\end{enumerate}
Write $Z$ for this tuple and $X$ for the indicator of a source edge between positions one and five. Put $p_z=\Pr(X=1\mid Z=z)$, with value zero on null events. These conditional probabilities average over the actual labels and their prime types.

\begin{theorem}[A weighted conditional degree test]\label{thm:degree356}
There are explicit weights $0\le w_z\le3/2$, positive on only $33$ tuples, such that every spanning $K_5$-free $G\subseteq H_I$ satisfies
\begin{align*}
 \Delta+\frac{g_+}{50}+\frac38m_{E_0R}+m_{E_1R}+\frac34m_{ED}
 &\le \frac{N^2}{\pi^2}\,\mathbb E\big[w_Z(X-1/5)\big]
       +O(N^2\epsilon_N).
\end{align*}
In particular, if $\sum_z w_z\Pr(Z=z)p_z\le \mathbb E[w_Z]/5$, then
\[
 e(G)\le e(C_I^{(4)})-\frac1{101}
 |E(G)\triangle E(C_I^{(4)})|+O(N^2\epsilon_N).
\]
This includes the case $p_z\le1/5$ on the positive-weight tuples. The weighted condition allows larger values on some of them.
\end{theorem}

\begin{proof}
We give the finite inequality and its verification first. In any five-position sample write $B$ for the sum of the triangle and four-clique existence indicators as in Theorem~\ref{thm:five355}. Let $u$ count source edges and $v$ absent mixed pairs. Call these $u+v$ pairs marked. For each marked pair $e$, let $a_e$ count its endpoints in $F$ and $b_e$ count the remaining positions in $F$. For distinct $i,j$, write $Z_{ij}$ for the tuple obtained by omitting $j$ and distinguishing $i$, and $X_{ij}$ for the source indicator of $ij$.

The file \texttt{degree356.json} specifies $w$ and an auxiliary array $q$ in units of $10^{-7}$. The five digits of a root key are the tuple above; absent keys have weight zero. The pair array is indexed from zero by $4a+b$. The certificate asserts
\begin{equation}\label{eq:local356}
 2B+v-\frac{51}{50}u
 \ge \sum_{e\ {\rm marked}}q_{a_e b_e}
 +\sum_{i\ne j}w_{Z_{ij}}(1/5-X_{ij}).
\end{equation}
To verify it, take all ten unordered pairs in lexicographic order, choose their edge bits in all ways except the all-one string, and assign the five class bits independently. The excluded graph cannot occur, since adjacent positions have distinct labels and $G$ is $K_5$-free. Count $B$ by testing each triple and quadruple for completeness. Loop over unordered pairs for the first sum and ordered pairs for the second, recomputing each tuple on the four remaining positions. Multiplication by $50\cdot10^7$ gives integer comparisons. The program \texttt{verify\_degree356.py} checks all $32736$ cases, including the cases with no marked pair, and the bounds on the weights.

We next show that the first sum has nonnegative expectation. Fix the labels and full types on a marked pair. Let $T$ consist of the primes in $S$ not used by those labels. If $a=0$, at least two primes have been used, so $|T|\le5$. If $a=1$, then $|T|\le6$, and if $a=2$, then $T=S$. The conditional number $b$ of remaining $F$ positions is the number still unoccupied after distributing the primes in $T$ over three positions. For each such prime $p$, every remaining position has probability $1/(p-1)$ of receiving it, with at most one recipient. Start the count vector at $(0,0,0,1)$ and for each $p$ replace it simultaneously by
\[
 d'_k=(p-1-k)d_k+(k+1)d_{k+1},\qquad 0\le k\le3,\quad d_4=0.
\]
The two terms correspond to retaining $k$ empty positions and losing one from $k+1$. The final probabilities are $d_k/\prod_{p\in T}(p-1)$. The same verifier checks $\sum_k d_k q_{ak}\ge0$ for all $120+127+1=248$ choices of $(a,T)$. Marking depends only on the exposed pair, so these comparisons apply without conditioning on any other edge.

Take expectations in \eqref{eq:local356}. Exchangeability gives twenty identical ordered terms. With $L=N^2/(20\pi^2)$, the compatible-pair law gives
\[
 L\mathbb E u=g_++O(N^2\epsilon_N),\qquad
 L\mathbb E v=m_{CF}+O(N^2\epsilon_N).
\]
For the latter identity, mixed pairs failing coprimality above $Y$ contribute only the large-prime error. The auxiliary estimate of Theorem~\ref{thm:five355}, including the correction at $5$, gives $2L\mathbb E B\le M_5+O(N^2\epsilon_N)$. Combining these bounds and using $\Delta=g_+-m_{CF}-m$ proves the claim. The stability factor follows from $|E(G)\triangle E(C_I^{(4)})|=2g_+-\Delta$.
\end{proof}

\begin{corollary}[A frequent high-degree group]\label{cor:frequent356}
Suppose $\liminf\Delta/N^2=\lambda>0$ along a sequence of spanning $K_5$-free graphs. Put $s=\pi^2\lambda/3$. Then
\[
 \liminf\Pr(w_Z>0,\ p_Z>1/5+s)\ge s.
\]
Along an infinite subsequence one fixed positive-weight tuple has probability at least $s/66$ and conditional source probability above $1/5+s$.
\end{corollary}
\begin{proof}
The weighted expectation is at most $(3/2)(s+\Pr(w_Z>0,\ p_Z>1/5+s))$. Its lower limit is at least $\pi^2\lambda$ by the theorem. For all sufficiently large indices the indicated event has probability at least $s/2$. Apply the pigeonhole principle to the $33$ tuples and pass to a subsequence.
\end{proof}

\subsection{Weighted triangle covers and three conditional degree thresholds}

Use the five residual positions, the class bits $0=C$, $1=F$, and the tuple $Z$ of Theorem~\ref{thm:degree356}. A triangle cover of the sample is a set of positions meeting every triangle. We allow the cost of covering a position to depend on the classes of the other four positions. This permits different costs for samples having the same triangle count.

\begin{lemma}[Arithmetic budget for a triangle cover]\label{lem:cover357}
For $a\in\{0,1\}$ and $0\le b\le4$ fix costs $0\le h_{ab}\le8/5$. Give a position of class $a$ cost $h_{ab}$ if exactly $b$ of the other four positions belong to $F$. Denote the minimum total cost of a triangle cover by $\tau_h$.

For $T\subseteq S$ write $\nu_{n,T}$ for the law of the number of empty positions among $n$ positions when each $p\in T$ independently occupies each specified position with probability $1/(p-1)$, occupying at most one position. Suppose that
\[
 \sum_{b=0}^4\nu_{4,T}(b)h_{ab}\le1
 \quad\text{whenever}\quad |T|\le6+a.
\]
Then, with $L=N^2/(20\pi^2)$,
\[
 2L\,\mathbb E\tau_h\le
 m_{DR}+m_{E_0R}+\tfrac45m_{ED}+O(N^2\epsilon_N).
\]
\end{lemma}
\begin{proof}
Use the auxiliary positions in $D$ and $A=\{x\in E_0:5\nmid x\}$ from Theorem~\ref{thm:five355}. When the auxiliary edge is present, the residual positions missing at least one auxiliary adjacency meet every triangle by $K_5$-freeness. Charge the cost of each such position to each failed adjacency there. When the auxiliary edge is absent, charge $16/5$ to that absence. Indeed, a noncomplete graph on five positions has a triangle-free triple containing a nonadjacent pair, so the other two positions form a cover. Completeness is excluded even when some labels coincide.

For a fixed residual position expose its label and the $D$ label. At every prime in $S$ unused by this pair the remaining four residual positions have the law in the statement. This also holds at $5$, since the five residual positions and the $D$ position are precisely the six positions eligible at that prime. If the residual class is $C$, at least one prime of $S$ was used. Thus the conditional expected cost is at most one, including when the exposed pair is absent. For an absence to $A$ use the pointwise bound $8/5$. The estimates for the three kinds of absences in Theorem~\ref{thm:five355} now give coefficients $1$, $(8/5)(5/8)=1$, and $(16/5)(1/4)=4/5$, respectively, after multiplication by $2L$. This proves the lemma.
\end{proof}

\begin{theorem}[Three weighted degree tests]\label{thm:tiers357}
For each row of the following table there is a weight function $0\le w_z<2$ on the tuples of Theorem~\ref{thm:degree356}. The third column counts its positive entries.
\[
 \begin{array}{c|c|c|c}
 r&c&|\{z:w_z>0\}|&c/(2+c)\\ \hline
 1/5&7/100&32&7/207\\
 21/100&1/25&29&1/51\\
 11/50&1/100&28&1/201
 \end{array}
\]
Every spanning $K_5$-free $G\subseteq H_I$ satisfies, for each row,
\[
 \Delta+c g_++m_{E_1R}+\tfrac15m_{ED}
 \le \frac{N^2}{\pi^2}\mathbb E[w_Z(X-r)]+O(N^2\epsilon_N).
\]
In particular, if $\sum_z w_z\Pr(Z=z)p_z\le r\,\mathbb E w_Z$, then
\[
 \Delta\le-\frac{c}{2+c}|E(G)\triangle E(C_I^{(4)})|
 +O(N^2\epsilon_N).
\]
The weights depend on the row. A common upper bound on all the $p_z$ can be used to select any row whose threshold it satisfies.
\end{theorem}
\begin{proof}
Retain the notation $u,v,a_e,b_e,Z_{ij},X_{ij}$ of Theorem~\ref{thm:degree356}. Each record of \texttt{degree357.json} gives $100r,100c$ in fields \texttt{t,c}, and integer arrays \texttt{cost}, \texttt{pair}, \texttt{weights} in units of $10^{-8}$. These encode $h_{ab}$ at index $5a+b$, $q_{ab}$ at index $4a+b$, and $w_z$ by the five digits of $z$, respectively. Indices start at zero and omitted tuple weights vanish. The finite inequality is
\[
 2\tau_h+v-(1+c)u\ge
 \sum_{e\ {\rm marked}}q_{a_e b_e}
 +\sum_{i\ne j}w_{Z_{ij}}(r-X_{ij}).
\]
To reproduce it, take the $1023$ noncomplete edge masks on five positions and all $32$ class assignments. List all triples with all three edges present. Minimize the sum of the indicated costs over the subsets of the five positions intersecting every listed triple. Compute the two sums by the unordered and ordered pair loops of Theorem~\ref{thm:degree356}. Multiplication by $10^{10}$ makes the comparison integral.

For the arithmetic checks, initialize $d_n=1$ and all other counts at zero. For each prime in $T$ update simultaneously by
\[
 d'_k=(p-1-k)d_k+(k+1)d_{k+1},\qquad 0\le k\le n,\quad d_{n+1}=0.
\]
As in Theorem~\ref{thm:degree356}, division by $\prod_{p\in T}(p-1)$ gives $\nu_{n,T}$. For $n=3$ check nonnegative mean of $q_{ab}$ over the same $248$ pair laws as there. For $n=4$ check the $127+128=255$ cost inequalities of Lemma~\ref{lem:cover357}. The verifier \texttt{verify\_degree357.py} performs all these comparisons. The independent program \texttt{crosscheck357.py} uses inclusion-exclusion for the laws and maximizes the weight of a triangle-free induced subset to evaluate the complementary cover.

The pair sum therefore has nonnegative expectation. Multiply the expected finite inequality by $L$ and use the lemma together with $L\mathbb E u=g_++O(N^2\epsilon_N)$ and $L\mathbb E v=m_{CF}+O(N^2\epsilon_N)$. Exchangeability gives twenty copies of the rooted expectation. Subtracting the missing interclass counts gives the claimed bound. The stability estimate follows from the identity $|E(G)\triangle E(C_I^{(4)})|=2g_+-\Delta$.
\end{proof}

\begin{corollary}[Frequent groups above one fifth]\label{cor:freq357}
On any sequence with $\liminf\Delta/N^2=\lambda>0$, put $s=\pi^2\lambda/4$. For each row of Theorem~\ref{thm:tiers357},
\[
 \liminf\Pr(w_Z>0,\ p_Z>r+s)\ge s.
\]
In particular, along an infinite subsequence one fixed tuple among the $28$ positive entries of the last row has probability at least $s/56$ and conditional source probability greater than $11/50+s$.
\end{corollary}
\begin{proof}
The expectation in the theorem has lower limit at least $\pi^2\lambda$ and is at most $2s+2\Pr(w_Z>0,\ p_Z>r+s)$. Apply the pigeonhole principle to the last row.
\end{proof}

\subsection{Six residual positions and simultaneous triangle covers}

Take six residual positions with the primewise coupling for $5\le p\le Y=(\log N)/2$. This uses the full capacity at $5$. As before, class bits $0,1$ stand for $C,F$. For $n=4,5$ expose the first $n$ labeled positions, distinguishing position one. Record the tuple $Z_n$ of Theorem~\ref{thm:degree356} on these $n$ positions: the distinguished class bit, the number in $F$, the two degrees of the distinguished position within and across classes, and the number of edges induced by the distinguished class. Write $X$ for the indicator that positions one and six form a source edge. The four-position law agrees with the earlier test by exchangeability and restriction.

\begin{lemma}[Cost depending on an omitted position]\label{lem:omit358}
For a position $j$ of class $f$ omit $j$ and take a minimum weight triangle cover of the five remaining positions. A position of class $a$ costs $h_{fab}$, where $b$ counts the positions in $F$ among the other four remaining positions. Denote the minimum by $\tau_j$. Suppose $0\le h_{fab}\le8/5$ and
\[
 \sum_{b=0}^4\nu_{4,T}(b)h_{fab}\le1
\]
for $T\subseteq S$ with $|T|\le5+f+a$ if $f+a<2$, and for $T=S$ if $f+a=2$. With $L=N^2/(20\pi^2)$,
\[
 \frac{L}{3}\mathbb E\sum_{j=1}^6\tau_j
 \le m_{DR}+m_{E_0R}+\tfrac45m_{ED}+O(N^2\epsilon_N).
\]
\end{lemma}
\begin{proof}
For fixed $j$ keep its prime occupations from $5$ through $Y$ and replace its label by an independent uniform draw in $D$ with these occupations. Its original bit $f$ still records whether the replacement avoids $S$. Supply the auxiliary in $A=\{x\in E_0:5\nmid x\}$ by giving it each unused prime $p\ge7$ through $Y$ with conditional probability $1/(p-5)$, independently across primes. Indeed, the probability of no occupation among six positions is $(p-5)/(p+1)$, so the resulting seven positions have the required law. At $5$ the auxiliary in $A$ never receives the prime. This gives precisely the auxiliary experiment of Theorem~\ref{thm:five355}.

Upon exposing the $D$ label and a remaining label of class $a$, the primes of $S$ unused by this pair form a set $T$ in the indicated range. In particular, if $f=a=0$ then the pair uses at least two distinct primes. The other four positions have empty-count law $\nu_{4,T}$, so the mean cost at an absence to $D$ is at most one. The cost at an absence to $A$ is bounded by $8/5$, and a failed auxiliary edge costs at most $16/5$ as in Lemma~\ref{lem:cover357}. That proof therefore bounds $2L\mathbb E\tau_j$ by the right side. Average over $j$. This argument requires only the six separate extensions of the same residual law.
\end{proof}

\begin{theorem}[Six-position conditional degree tests]\label{thm:six358}
For each row below there is a function $0\le w_z<3$ of $Z_n$, with the indicated number of positive entries. Write $s_n=1$ for $n=4$ and $s_n=5/4$ for $n=5$.
\[
\begin{array}{c|c|c|c|c}
 n&r&c&|\{z:w_z>0\}|&c/(2+c)\\ \hline
 4&1/5&2/25&31&1/26\\
 4&9/40&1/100&32&1/201\\
 5&47/200&1/100&51&1/201\\
 5&6/25&1/1000&53&1/2001
\end{array}
\]
For every spanning $K_5$-free $G\subseteq H_I$,
\[
 \Delta+c g_++m_{E_1R}+\tfrac15m_{ED}
 \le \frac{s_nN^2}{\pi^2}\mathbb E[w_{Z_n}(X-r)]
       +O(N^2\epsilon_N).
\]
Thus if $\mathbb E[w_{Z_n}X]\le r\mathbb E w_{Z_n}$, then
\[
 \Delta\le-\frac{c}{2+c}|E(G)\triangle E(C_I^{(4)})|
             +O(N^2\epsilon_N).
\]
Different rows use different weights. In particular the five-position conditions involve a different conditioning variable from the four-position conditions.
\end{theorem}
\begin{proof}
Let $u,v$ be the source and absent mixed counts on all six positions. Mark the pairs counted by either term. For a marked pair $e$ let $a_e$ count its endpoints in $F$ and $b_e$ count the remaining positions in $F$. For each $n$-subset $U$, $i\in U$ and $j\notin U$, let $Z(U,i)$ be the tuple on $U$ distinguished at $i$, and let $X_{ij}$ indicate a source edge. Write $d_4=1,d_5=5$. The finite certificate gives
\begin{align*}
 2\sum_j\tau_j+4v-4(1+c)u
 &\ge 4\sum_{e\ {\rm marked}}q_{a_e b_e}\\
 &\quad +d_n\sum_{U,i,j}w_{Z(U,i)}(r-X_{ij}).
\end{align*}
In this inequality all six covers are evaluated on the same graph. The record fields \texttt{n,t,c} of \texttt{degree358.json} specify $n,1000r,1000c$. Arrays \texttt{q,h} encode $q_{ab},h_{fab}$ at zero-based indices $5a+b,10f+5a+b$. The dictionary \texttt{w} uses the five tuple digits and defaults to zero. All three weight arrays are in units of $10^{-9}$.

Here are the exact checks. For each $T$ use the count recursion of Theorem~\ref{thm:tiers357} with four positions. Check the $375$ cover comparisons of Lemma~\ref{lem:omit358} and the $248$ inequalities $\sum_b\nu_{4,T}(b)q_{ab}\ge0$, using $|T|\le5+a$ for $a<2$ and $T=S$ for $a=2$. For each possible number of positions in $F$, put them first and enumerate the $2^{15}$ edge masks, discarding those containing a five-clique. For each omission minimize over all subsets meeting every remaining triangle. Evaluate the two sums by their defining loops and multiply by $10^{12}$ for an integer comparison. The program \texttt{verify\_degree358.py} uses permutations within the classes to reduce this to $4994$ orbits. Alternatively \texttt{crosscheck358.py} uses inclusion-exclusion for the prime laws and invokes \texttt{crosscheck358.cpp} to check all $228172$ admissible masks with classes in the specified order by maximizing complementary triangle-free weight.

The expected pair sum is nonnegative by conditioning on each marked pair, since the four other positions have the indicated law. Also $(2L/3)\mathbb E(u,v)=(g_+,m_{CF})+O(N^2\epsilon_N)$ componentwise by the fifteen compatible-pair counts. Multiply the expected finite inequality by $L/6$. The cover term is controlled by Lemma~\ref{lem:omit358}, and the rooted sum has $\binom6n n(6-n)$ identically distributed terms. Its multiplier after scaling is therefore $s_nN^2/\pi^2$. Subtract the missing interclass counts to obtain the result, using $|E(G)\triangle E(C_I^{(4)})|=2g_+-\Delta$ for stability.
\end{proof}

\begin{corollary}[Simultaneous necessary degree excess]\label{cor:excess358}
Let $\liminf\Delta/N^2=\lambda>0$ and $p_n(z)=\Pr(X=1\mid Z_n=z)$, with value zero on null events. For each row of Theorem~\ref{thm:six358} put $a=\pi^2\lambda/(6s_n)$. Then
\[
 \liminf\Pr(w_{Z_n}>0,\ p_n(Z_n)>r+a)\ge a.
\]
In particular the thresholds $9/40$ and $6/25$ must both be exceeded with positive frequency, in their respective experiments.
\end{corollary}
\begin{proof}
The weighted expectation has lower limit at least $\pi^2\lambda/s_n$. It is at most $3a$ plus three times the displayed probability.
\end{proof}

\subsection{An extension at the prime five}

In the six-position law of Theorem~\ref{thm:six358}, exactly one position receives the prime $5$. Call it the special position. The other five positions admit an extension by a sixth position avoiding $5$. The following observation lets us use this extension while retaining the five-position conditional probabilities and the auxiliary cost estimates of that theorem.

\begin{lemma}[A signed correction from the ordinary positions]\label{lem:extend359}
Let $Y_5$ be a real function of a graph on five positions with class bits, invariant under simultaneous permutation of positions and bits. Suppose for every $K_5$-free graph $H$ on six positions with arbitrary class bits that
\[
 \sum_{j=1}^6 Y_5(H-j)\ge0 .
\]
If $H$ is the sampled residual graph on six positions and $s$ its special position, then $\mathbb E Y_5(H-s)\ge0$.
\end{lemma}
\begin{proof}
Conditional on the index $s$, add a seventh position avoiding $5$. At each prime $7\le p\le Y$ unused by the original six positions, give it to the new position with probability $1/(p-5)$, independently over primes. The probability of being unused was $(p-5)/(p+1)$, so the seven positions have the symmetric primewise law above $5$. Draw the extra label uniformly within its full type in $R$. The six positions other than $s$ are now exchangeable, and their graph is $K_5$-free since a clique must select distinct labels. Each of their six deletions has the same distribution up to permutation as the original $H-s$. Taking the expected sum proves the assertion.
\end{proof}

\begin{theorem}[Five exposed positions with the extension at five]\label{thm:quarter359}
Use $Z_5,X$ from Theorem~\ref{thm:six358}. For each row there is a weight function $0\le w_z<2$ with the indicated support size.
\[
\begin{array}{c|c|c|c}
 r&c&|\{z:w_z>0\}|&c/(2+c)\\ \hline
 23/100&3/100&45&3/203\\
 47/200&1/50&45&1/101\\
 6/25&1/100&46&1/201\\
 1/4&1/500&64&1/1001\\
 251/1000&1/10000&62&1/20001
\end{array}
\]
Every spanning $K_5$-free $G\subseteq H_I$ satisfies
\[
 \Delta+c g_++m_{E_1R}+\tfrac15m_{ED}
 \le \frac{5N^2}{4\pi^2}\mathbb E[w_{Z_5}(X-r)]
       +O(N^2\epsilon_N).
\]
In particular $\mathbb E[w_{Z_5}X]\le r\,\mathbb E w_{Z_5}$ implies
\[
 \Delta\le-\frac{c}{2+c}|E(G)\triangle E(C_I^{(4)})|
             +O(N^2\epsilon_N).
\]
The weights are specific to each row.
\end{theorem}

\begin{proof}
Retain the notation of Theorem~\ref{thm:six358} with $n=5$. For a marked pair $e$ write $i_e=a_e+3\mathbf1_{s\in e}$, where $a_e$ counts endpoints in $F$. Since $s$ belongs to $C$, the possible indices are $0,\ldots,4$. As before $b_e$ counts the other positions in $F$. The certified local comparison on a six-position graph $H$ is
\begin{align*}
 2\sum_j\tau_j+4v-4(1+c)u
 &\ge 4\sum_{e\ {\rm marked}}q_{i_e b_e}+Y_5(H-s)\\
 &\quad+5\sum_{U,i,j}w_{Z(U,i)}(r-X_{ij}).
\end{align*}
Here $s$ can be any position in $C$. The separate deletion-sum check of Lemma~\ref{lem:extend359} also includes graphs with all six positions in $F$.

To check the pair term expose the special index and both labels of a marked pair. Let $T$ be the primes of $S\setminus\{5\}$ unused by the pair. Above $5$, each unused prime occupies any specified remaining position with probability $1/(p-1)$. When $s\notin e$, one of the four remaining positions is already in $C$ by virtue of $5$. Otherwise all four remaining positions avoid $5$. Therefore the law of $b_e$ is $\nu_{n,T}$ of Lemma~\ref{lem:cover357} with parameters as follows:
\[
\begin{array}{c|ccccc}
 i_e&0&1&2&3&4\\ \hline
 n&3&3&3&4&4\\
 |T|&\le4&\le5&6&\le5&\le6
\end{array}
\]
Indeed, each nonspecial endpoint in $C$ uses at least one of the six primes above $5$, and these uses are disjoint. The special endpoint may use further primes. The certificate gives $\sum_b\nu_{n,T}(b)q_{i_e b}\ge0$ in all $248$ cases. It also satisfies the $375$ cost conditions of Lemma~\ref{lem:omit358}, which are applied under the original six-position law, without conditioning on $s$.

For reproducibility, in \texttt{degree359.json} the fields \texttt{t,c} are $1000r,10000c$. The arrays \texttt{q,h} and dictionary \texttt{w} use the indices of Theorem~\ref{thm:six358}, replacing $a_e$ by $i_e$ in the pair array. The dictionary \texttt{y} encodes $Y_5$. Put the $k$ positions in $F$ first, number the ten pairs from zero in lexicographic order, and minimize the integer edge mask over permutations preserving the classes. The key is $1024k$ plus that minimum. All weights and signed entries use units of $10^{-9}$; missing dictionary keys have value zero.

The verifier \texttt{verify\_degree359.py} computes the prime laws by the empty-position recursion. On each of $4994$ six-position orbits it checks the deletion sum and tests every possible special position in $C$, multiplying the local comparison by $10^{13}$. The complementary computation in \texttt{crosscheck359.py} and \texttt{crosscheck359.cpp} uses inclusion-exclusion, enumerates all $228172$ admissible masks with classes in sorted order, and obtains each cover weight by maximizing the weight of a triangle-free induced subset.

Take expectations, using the nonnegative pair means and Lemma~\ref{lem:extend359}. The special index is now averaged out. The other terms have exactly the six-position law in Theorem~\ref{thm:six358}; in particular the rooted sum has thirty identically distributed terms. Multiplication by $L/6$ gives the factor $5N^2/(4\pi^2)$ and the asserted inequality. The distance identity $2g_+-\Delta=|E(G)\triangle E(C_I^{(4)})|$ gives the final statement.
\end{proof}

\begin{corollary}[A necessary excess above one quarter]\label{cor:freq359}
If $\liminf\Delta/N^2=\lambda>0$, put $a=\pi^2\lambda/5$. For the last row of Theorem~\ref{thm:quarter359},
\[
 \liminf\Pr\bigl(w_{Z_5}>0,\ p_5(Z_5)>251/1000+a\bigr)\ge a.
\]
\end{corollary}
\begin{proof}
The weighted expectation has lower limit at least $4\pi^2\lambda/5$ and is at most twice $a$ plus twice the displayed probability.
\end{proof}

\subsection{Observing the multiple of five and separating the primes five and seven}

In the six-position experiment let $s$ be the unique position occupied at $5$. For the first five exposed positions define
\[
 Z^*=(Z_5,\mathbf1_{\{s\le5\}}).
\]
The extra bit can be read from the exposed labels. It distinguishes the case where the sixth label must be divisible by five from the case where it must avoid five. As before $X$ indicates a source edge between the first and sixth positions.

\begin{theorem}[A conditional test with the occupation at five]\label{thm:flag360}
For each row there are weights $0\le w_z<2$ on the values of $Z^*$, positive on the indicated number of tuples.
\[
\begin{array}{c|c|c|c}
 r&c&|\{z:w_z>0\}|&c/(2+c)\\ \hline
 13/50&1/20&85&1/41\\
 27/100&3/100&80&3/203\\
 7/25&1/100&73&1/201\\
 57/200&1/1000&70&1/2001
\end{array}
\]
Put $w=w_{Z^*}$. Every spanning $K_5$-free $G\subseteq H_I$ satisfies
\[
 \Delta+c g_++m_{E_1R}+\tfrac15m_{ED}
 \le \frac{5N^2}{4\pi^2}\mathbb E[w(X-r)]+O(N^2\epsilon_N).
\]
Consequently $\mathbb E[wX]\le r\mathbb E w$ implies
\[
 \Delta\le-\frac{c}{2+c}|E(G)\triangle E(C_I^{(4)})|
             +O(N^2\epsilon_N).
\]
The rows have different weights. A bound conditional only on $Z_5$ does not in general imply the same bound conditional on $Z^*$.
\end{theorem}
\begin{proof}
Use the local comparison of Theorem~\ref{thm:quarter359} with the following change in its rooted sum. For each $U,i,j$ use the key
\[
 (Z(U,i),\mathbf1_{\{s\in U\}}).
\]
The full comparison to be checked is
\begin{align*}
 2\sum_j\tau_j+4v-4(1+c)u
 &\ge 4\sum_{e\ {\rm marked}}q_{i_e b_e}+Y_5(H-s)\\
 &\quad+5\sum_{U,i,j}w_{(Z(U,i),\mathbf1_{\{s\in U\}})}(r-X_{ij}).
\end{align*}
The four records in \texttt{degree360.json} use the scales and indices of Theorem~\ref{thm:quarter359}, appending the sixth bit to each root key. In particular the fields \texttt{t,c} are $1000r,10000c$, and all four weight tables use units of $10^{-9}$. For each admissible graph and class assignment, check the deletion sum of Lemma~\ref{lem:extend359} and loop over every possible $s$ of class $C$. In the rooted sum the bit is zero precisely for $j=s$. Multiplication by $10^{13}$ gives integer comparisons. The program \texttt{verify\_degree360.py} checks the $4994$ orbits as well as the $248$ pair laws and $375$ cover inequalities per row. The independent computation in \texttt{crosscheck360.py} and \texttt{crosscheck360.cpp} checks all $228172$ class-sorted masks per row. It starts with the bit set to one and replaces the contribution for $j=s$ by its bit-zero value.

The expectation of the pair term is nonnegative by the same conditioning on $s$ and the pair labels as in Theorem~\ref{thm:quarter359}. The deletion correction has nonnegative mean by Lemma~\ref{lem:extend359}. Under permutations of the six positions the special index moves with its label. The thirty rooted terms therefore still have identical expectations, now with the additional bit. The cover estimate and multiplication by $L/6$ give the result as before.
\end{proof}

\begin{theorem}[Seven simultaneous completions avoiding five and seven]\label{thm:seven360}
Retain the weights of any row of Theorem~\ref{thm:flag360}. Given the first five labels, let $q$ be the conditional probability that position six avoids both $5$ and $7$. Thus $q=0$ if $s=6$. Otherwise $q=1$ if a prime-$7$ occupation has already occurred, and $q=2/3$ if it has not. Put
\[
 W=\mathbb E w,\qquad Q=\mathbb E[wq],\qquad
 A=\mathbb E[wX\,\mathbf1_{\{5\mid x_6\ {\rm or}\ 7\mid x_6\}}],
\]
where $x_6$ denotes the sixth label. On exposures with $q>0$ one can draw seven further labels $y_1,\ldots,y_7$, each with the conditional law of $x_6$ given avoidance of $5,7$, and with pairwise disjoint prime occupations through $Y$. Let $K$ count the source edges from the first position to these seven positions, counting positions separately, and set $K=0$ when $q=0$. For this coupling set
\[
 P=\mathbb E\left[wq\binom K2/21\right].
\]
Then
\[
 \Delta+c g_++m_{E_1R}+\tfrac15m_{ED}
 \le\frac{5N^2}{4\pi^2}\left(A+Q/7+3P-rW\right)+O(N^2\epsilon_N).
\]
\end{theorem}
\begin{proof}
At a prime $p\ge11$ through $Y$ unused by the five exposed positions, the original conditional occupation probability is $1/(p-4)$. Give the prime to each specified new position with this probability and to no position with the remaining probability. This is possible because $p-4\ge7$. Use independent choices across primes, exclude all previously used primes, and draw labels independently within their prescribed full types in $R$. The conditioning at $5,7$ does not alter the later prime laws. At $7$ the unused-prime conditional occupation probability is $1/3$, proving the formula for $q$.

Conditional exchangeability gives $\mathbb E[wX]=A+\mathbb E[wqK]/7$. Since $K\le1+\binom K2$ for every nonnegative integer $K$, the assertion follows. In particular the construction uses twelve positions in total, with only the five original positions eligible for the two smallest residual primes on the avoidance branch.
\end{proof}

\begin{corollary}[A two-prime alternative for positive excess]\label{cor:alternative360}
Use the last row of Theorem~\ref{thm:flag360}. If $\liminf\Delta/N^2=\lambda>0$, then
\[
 \liminf\left(A+3P-\frac{199}{1400}W\right)\ge\frac{4\pi^2\lambda}{5}.
\]
For all sufficiently large indices at least one of the following holds, with constants depending only on $\lambda$:
\begin{enumerate}
\item There are $\gg_\lambda N^2$ source edges with an endpoint divisible by $5$ or $7$.
\item There are $\gg_\lambda N^3$ ordered triples of distinct pairwise coprime residual labels $(x,y,z)$ with $xy,xz$ source edges and both $y,z$ prime to $35$.
\end{enumerate}
\end{corollary}
\begin{proof}
Use $Q\le W$ and $57/200-1/7=199/1400$. Thus at least one of $A,P$ is bounded below by a positive constant depending only on $\lambda$ at each sufficiently large index. In the first case use $w<2$ and the compatible-pair estimate of Theorem~\ref{thm:prime354}.

For the other case extend the draw of the seven new positions to exposures with $q=0$ by the same rule above $7$, always excluding $5,7$ from the new labels. This leaves $P$ unchanged. Since $wq\le2$, the probability that $x_1y_1,x_1y_2$ are both source edges is at least $P/2$. At every $p\ge11$ through $Y$ the three positions $x_1,y_1,y_2$ each receive the prime with probability $1/(p+1)$ and at most one receives it: the probability the original five leave it unused is $(p-4)/(p+1)$. This gives exactly the triple law used in Lemma~\ref{lem:res352} above $7$. Prescribing avoidance at $5,7$ for the two new labels changes the second-moment bound there by at most a constant. Thus the likelihood ratio relative to three independent uniform residual labels has bounded second moment. Cauchy--Schwarz gives positive ordinary density of triples having both indicated edges and no shared prime through $Y$ between the tips. Equal tips account for $O(N^2)$ triples, and distinct tips sharing a prime above $Y$ account for $O(N^3\epsilon_N)$ by the large-prime estimate. Removing these exceptions proves the assertion.
\end{proof}

\subsection{Excluding five at the tip and testing both branches together}

\begin{theorem}[Weights supported on exposures containing the multiple of five]\label{thm:support361}
The conclusions of Theorem~\ref{thm:flag360} hold for the following additional rows, with $w_{(z,0)}=0$ for every $z$.
\[
\begin{array}{c|c|c|c}
r&c&|\{z:w_z>0\}|&c/(2+c)\\ \hline
3/20&1/10&49&1/21\\
9/50&3/100&43&3/203\\
39/200&1/125&37&1/251\\
1/5&1/1000&35&1/2001
\end{array}
\]
In particular only tips prime to five contribute to $\mathbb E[wX]$. The root may be divisible by five.
\end{theorem}
\begin{proof}
Use the local inequality in Theorem~\ref{thm:flag360} with the records of
\texttt{degree361.json} in the same units. For a fixed distinguished position $s$ omit $j=s$ from the rooted sum. This leaves five choices of $j$ and five of $i$ for each $j$. In taking expectations retain the normalization for thirty terms, since the omitted terms are identically zero with the extra bit included.

For reproducibility, \texttt{verify\_degree361.py} checks the final bit of every nonzero key, the weight bounds, the $248$ pair and $375$ cover comparisons per row and the local inequality on $4994$ orbits for every admissible choice of $s$. In units of $10^{-13}$ the minimum slacks on configurations with a marked pair are respectively
\[
398345000,\quad398480000,\quad398470000,\quad398480000.
\]
The check in \texttt{crosscheck361.py} with \texttt{crosscheck361.cpp} separately enumerates $228172$ class-sorted masks per row. Thus the expectation argument of Theorem~\ref{thm:flag360} applies without a change of scale.
\end{proof}

\begin{corollary}[A restricted alternative]\label{cor:seven361}
Use the last row of Theorem~\ref{thm:support361} and the construction and notation $W,Q,q,K,P$ of Theorem~\ref{thm:seven360}. Put
\[
 A_7=\mathbb E[wX\mathbf1_{\{7\mid x_6\}}],\qquad
 Z_0=\frac1{14}\mathbb E[wq(K-1)(K-2)].
\]
If $\liminf\Delta/N^2=\lambda>0$, then
\[
 \liminf\left(A_7+3P-Z_0-\frac{W-Q}{7}-\frac{2W}{35}\right)
 \ge\frac{4\pi^2\lambda}{5}.
\]
For each sufficiently large index either there are $\gg_\lambda N^2$ edges inside $C$ with an endpoint divisible by seven and prime to five, or there are $\gg_\lambda N^3$ ordered triples of distinct pairwise coprime residual labels $(x,y,z)$ with $xy,xz$ source edges and both tips $y,z$ prime to $35$.
\end{corollary}
\begin{proof}
On the support of $w$ only the occupation at seven can prevent avoidance of both primes. Hence
\[
 \mathbb E[wX]=A_7+\mathbb E[wqK]/7=A_7+Q/7+3P-Z_0,
\]
by expanding $(K-1)(K-2)$. Subtract $W/5$ and apply Theorem~\ref{thm:support361}. Both $Z_0$ and $W-Q$ are nonnegative. A positive lower bound on $A_7$ counts only $CC$ edges since the tip belongs to $C$. Apply the pair and triple estimates in the proof of Corollary~\ref{cor:alternative360} to $A_7$ and $P$ respectively.
\end{proof}

\begin{theorem}[A common test for missing edges]\label{thm:joint361}
For any row of Theorem~\ref{thm:support361} one can use a single array of eighteen auxiliary positions to test both kinds of tips. Work on $w>0$, setting the statistics below to zero elsewhere. Write $x=x_1$. Give each ordinary tip $y_i$ weight $\alpha_{y_i}=q/7$. When $q<1$ include one additional tip $z$ divisible by seven with weight $1-q$. Let $\mathcal T$ consist of the tips in the class of $x$, and put $a=\sum_{t\in\mathcal T}\alpha_t$.

Use six positions in each of $D,E_0$ and the residual class opposite to $x$. Call a triple with one position in each group intact if it forms a $K_4$ with $x$ in $G$. Let $h$ be the fraction of the $216$ triples intact. Define $J$ to be the total weight of tips in $\mathcal T$ for which no intact triple is adjacent in all three positions to the tip. In particular $J=a$ if $h=0$.

Let $b_x,b_t$ count nonadjacencies from $x,t$ respectively to the array, and $b_*$ the number of nonadjacent pairs between different groups of the array. All counts are by position. Put
\[
 B=b_x/6+b_*/36,\qquad T=\tfrac16\sum_{t\in\mathcal T}\alpha_t b_t.
\]
Then
\[
 hJ\le T,\qquad J\le\min\{a,aB+T\},
\]
and the array can be sampled so that
\[
 \Delta+c g_++m_{E_1R}+\tfrac15m_{ED}
 \le\frac{5N^2}{4\pi^2}\mathbb E[w(J-r)]+O(N^2\epsilon_N).
\]
Thus $\mathbb E[w\min\{a,aB+T\}]\le rW$ suffices for the stability conclusion of Theorem~\ref{thm:flag360}.
\end{theorem}
\begin{proof}
Use the seven ordinary tips of Theorem~\ref{thm:seven360}. If seven is available, copy the occupations above seven through $Y$ of $y_1$ to $z$, include seven and exclude five, and sample its label independently within that full residual type. This gives the required conditional marginal at seven by independence across primes. No pair of tips is tested for adjacency. With
\[
 U=\sum_{t\in\mathcal T}\alpha_t\mathbf1_{\{xt\in E(G)\}}
\]
we therefore have $\mathbb E[wU]=\mathbb E[wX]$.

For the three groups prescribe respectively the singleton types $\{3\},\{2\}$ and either the empty type if $x\in C$ or $\{5\}$ if $x\in F$, through $23$. These prescriptions are compatible on all tested pairs, since in the latter case every tested tip is in $F$. At each prime $23<p\le Y$ the five original positions and seven ordinary tips use twelve mutually exclusive slots, each of probability $1/(p+1)$. If none is occupied, give the prime to each specified auxiliary position with probability $1/(p-11)$, mutually exclusively, leaving it unused with the remaining probability. This is feasible since $p\ge29$. Make these choices independently across primes and sample labels uniformly and independently within the resulting types. The extra tip uses the slot of $y_1$ above $23$. Thus every tested pair avoids common primes through $Y$. Nonadjacencies include any conflicts above $Y$.

A source tip joined to an intact triple would give a $K_5$ together with $x$, so $U\le J$. Choose a uniform triple from the array. Each missing root incidence spoils a fraction $1/6$ of triples and each missing pair between groups spoils $1/36$. Hence $1-h\le B$. For each tip counted in $J$, every intact triple contains a nonneighbor of that tip, giving $h\le b_t/6$. Summing yields $hJ\le T$, and $(1-h)J\le aB$ proves the second bound. In particular the root and intergroup defects enter once with total coefficient scaled by $a\le1$, even when several tips are blocked. The stated excess estimate follows by substituting $\mathbb E[wU]\le\mathbb E[wJ]$ in Theorem~\ref{thm:support361}.
\end{proof}

\subsection{A simultaneous obstruction to the eight weighted tests}

The sufficient conditions above can fail even on maximal graphs arbitrarily close to the canonical cut. Here maximality is relative to the coprime host and means that adding any missing host edge creates a $K_5$.

\begin{theorem}[Independent switches of the two residual colors]\label{thm:flip362}
Let $I=[1,N]$ and fix $0<t<1$. There exist maximal $K_5$-free graphs $G\subseteq H_I$ satisfying, with $d=|E(G)\triangle E(C_I^{(4)})|$,
\[
 d=\left(\frac{t(1-t)}{\pi^2}+o(1)\right)N^2,\qquad
 \Delta=-\left(\frac{303245}{3483648}+o(1)\right)d .
\]
Simultaneously for all eight rows of Theorems~\ref{thm:flag360} and~\ref{thm:support361},
\[
 \liminf W>0,\qquad
 \liminf\frac{\mathbb E[wX]}{W}>r+\frac1{1000}.
\]
In particular neither of the upper bounds for weighted source mass using $J$ or $\min\{a,aB+T\}$ in Theorem~\ref{thm:joint361} can be universally bounded by $rW+o(1)$ on maximal graphs, even under $d\le\delta N^2$ for any fixed $\delta>0$.
\end{theorem}
\begin{proof}
Keep $E,D$ unchanged. Independently for each residual label reverse its canonical color with probability $t$. Retain precisely the host edges between different resulting colors. This gives a four-partite graph. With probability tending to one both residual colors contain at least three primes in $(N/2,N]$, since the number of such primes tends to infinity and each starts in $F$ for large $N$. Every missing host edge has two residual endpoints of the same new color. Choose a prime of the opposite residual color in this interval different from both endpoints. Its only multiple in $I$ is itself. Together with $2,3$ it completes the missing pair to a $K_5$ upon insertion of the edge. This proves maximality.

There are $(1/(2\pi^2)+o(1))N^2$ unordered residual host pairs, by multiplying the density $1/9$ of ordered residual pairs by $\prod_{p\ge5}(1-p^{-2})$ and dividing by two. Conditional on such a pair the asymptotic probability of different original colors is
\[
 b=2\left(\prod_{p\in S}\frac p{p+1}-\prod_{p\in S}\frac{p-1}{p+1}\right).
\]
Indeed the products give the probability that the first endpoint avoids $S$ and that both avoid $S$, respectively, by the compatible pair law. Each edge status changes with probability $2t(1-t)$. The mean signed change divided by the mean distance consequently tends to $1-2b=-303245/3483648$. Both counts have variance $O(N^3)$ since disjoint pairs use independent switches.

For the weighted tests the class bits remain the original ones. Compute first in an ideal experiment with independent switches at all six positions and with adjacency exactly when the new bits differ. Write $u=t$, $v=1-t$. For a given row let $W_k,X_k$ be the sums of the mean weights $w,wX$, respectively, over the $\binom6k$ specified switch sets of size $k$, averaging over the prime occupations. Thus the ideal means are the sums of these coefficients times $u^kv^{6-k}$. Complementing all switches preserves every adjacency, so the coefficients are symmetric under $k\mapsto6-k$.

Here are the exact finite comparisons needed. Put $H_k=1000X_k-(1000r+1)W_k$. For each row,
\[
 W_0=X_0=0,\quad W_1>0,\quad H_1>0,\quad H_2>0,\quad
 2H_1+2H_2+H_3>0.
\]
To reproduce them, start with all six bits equal to one. At each $p\in S$ clear any one specified bit with multiplicity one or do nothing with multiplicity $p-5$, recording whether the bit cleared at five is among the first five. For every resulting state run through the $64$ new color strings. If the original class of the root occurs $m$ times among the first five and $k'$ of those positions differ in new color from the root, its internal degree is $k'$ and its class induces $k'(m-k')$ edges. The cross degree counts opposite original bits among the first five differing in new color from the root. Read the corresponding six-digit key, and for $X_k$ require equal original and different new colors at positions one and six. The program \texttt{check\_flip362.py} performs these integer comparisons with common denominator $10^9\prod_{p\in S}(p+1)$.

The polynomial for the difference of the ideal means scaled as in $H_k$ is
\[
 uv\left[H_1(u^4+v^4)+H_2uv(u^2+v^2)+H_3u^2v^2\right]
 \ge (uv)^3(2H_1+2H_2+H_3)>0.
\]
This proves strict separation throughout the open interval.

Finally each individual position has label probabilities $O(1/N)$ by the one-position prime law and period counting. Indeed relative to uniform residual sampling the type likelihood ratio is at most $\prod_{p\ge5}(1-p^{-2})^{-1}$ up to a factor $1+o(1)$. Each position pair has the compatible pair law through $Y$, so collisions and conflicts above $Y$ have probability $o(1)$ in total. Outside these exceptions the graph experiment averaged over switches agrees with the ideal experiment. Changing a single label's switch affects either weighted mean by $O(1/N)$, since the label must occur in the sample and weights are bounded. Bounded differences therefore give variance $O(1/N)$ for each mean over the random graphs. All finitely many limits and maximality can be realized simultaneously. The final assertion follows from $U\le J\le\min\{a,aB+T\}$ and the identity for $\mathbb E[wU]$ in Theorem~\ref{thm:joint361}, taking $t$ sufficiently small.
\end{proof}

\subsection{Neighborhood replacement and ordered deletion in the residual graph}

Take a maximum $K_5$-free subgraph $G$ of $H_I$, breaking ties by minimizing
$m=m_{ER}+m_{DR}+m_{ED}$. Write $F_R=G[R]$. For $x\in R$ let $m_x$ count its missing host edges to $E\cup D$, let $L_x=F_R[N_{F_R}(x)]$, and let $\tau$ denote minimum vertex cover size. Thus $L_x$ is the graph of triangles at $x$ with the center removed.

\begin{theorem}[Local replacement and simultaneous repair]\label{thm:repair363}
For every vertex $x$,
\[
 d_G(x)=\max\{|A|: A\subseteq N_{H_I}(x),\ G[A]\text{ is }K_4\text{-free}\}.
\]
For $x\in R$ we have
\[
 d_{F_R}(x)-m_x\ \ge\ \alpha(F_R[N_{H_I}(x)\cap R]),
 \qquad \tau(L_x)\ge m_x+\mathbf1_{\{m_x>0\}} .
\]
If $m_x>0$ the first inequality is strict and there are at least
$\lceil(m_x+1)/2\rceil$ residual triangles through $x$ disjoint outside $x$.

More generally order a subset $B\subseteq R$ first, leaving $R\setminus B$ last. For each $x\in B$ let $V_x$ be all residual vertices after $x$. If $\sum_{x\in B}m_x>0$, then
\[
 \sum_{x\in B}\tau(L_x[V_x\cap V(L_x)])>\sum_{x\in B}m_x.
\]
For $B=R$ the right side can be replaced by $m$ whenever $m>0$.
\end{theorem}
\begin{proof}
Replacing all edges at $x$ by the star to $A$ creates a forbidden clique precisely when $G[A]$ contains a $K_4$. For residual $x$ take all its host neighbors in $E,D$ together with a maximum independent subset of its residual host neighbors. These three independent sets induce a $K_4$-free graph. Equality with $m_x>0$ would improve the tie breaker. The independent set can in particular have size at least $d_{F_R}(x)-\tau(L_x)$. The endpoints of any maximal matching cover $L_x$, giving the triangle assertion.

For each $x\in B$ delete its edges to a minimum cover of the indicated later link, using the original graph throughout. Each deletion has a unique earlier endpoint. Every residual triangle meeting $B$ loses an edge at its earliest vertex. Restore all missing host edges from $B$ to $E\cup D$. Any new $K_5$ would contain a restored edge and a residual triangle meeting $B$, since $E,D$ are independent. When $B=R$ we can also restore all missing $ED$ edges. Maximal edge count and the tie breaker give the strict comparisons.
\end{proof}

\begin{theorem}[A cut correction to the sum of link covers]\label{thm:order363}
For an arbitrary spanning $K_5$-free $G$, choose any vertex cover $P_x$ of each $L_x$ and draw an arc $x\to y$ for $y\in P_x$. Write
\[
 A=\sum_x |P_x|,\qquad b_x=|P_x|-|\{y:x\in P_y\}|.
\]
For an ordered partition $\mathcal B=(B_1,\ldots,B_s)$ of $R$, let $D(\mathcal B)$ be the number of arcs going from a later block to an earlier block minus the number going from an earlier block to a later one. Put $D_*=\max_{\mathcal B}D(\mathcal B)$. Then
\[
 \Delta\le \frac{A-D_*}{2}-m+O(N^2\epsilon_N)
 \le \frac A2-\frac14\sum_{x\in R}|b_x|-m+O(N^2\epsilon_N).
\]
Consequently for the tie-broken maximum with $m>0$, writing $s_x=|P_x|-m_x$, we necessarily have
\[
 \sum_x s_x>m_{ER}+m_{DR}+2m_{ED}+D_* .
\]
If $\liminf\Delta/N^2=\lambda>0$ the lower limit of the difference between the two sides divided by $N^2$ is at least $2\lambda$.
\end{theorem}
\begin{proof}
Randomly order each block internally. Delete the underlying edge of each forward arc. Even for two opposite arcs the edge is deleted only once. In every triangle the earliest vertex sends an arc to at least one of the other two. Thus the remaining residual graph is triangle-free, with expected deletion count $(A-D(\mathcal B))/2$. Apply Theorem~\ref{thm:residual-turan-exact} and subtract $m$. Putting all positive-imbalance vertices last gives $D(\mathcal B)=\sum_{b_x>0}b_x=\sum_x|b_x|/2$, allowing one block if all imbalances vanish. For the selected maximum the deletions must cost strictly more than $m$ if $m>0$, since all initial cross edges can then be restored. Substituting $A=\sum_x s_x+m_{ER}+m_{DR}$ proves the claims.
\end{proof}

The order can also be chosen before the covers. Define
\[
 \Phi(F_R)=\min_{\pi}\sum_{x\in R}
 \tau\bigl(L_x[\{y\in V(L_x):\pi(y)>\pi(x)\}]\bigr),
\]
where $\pi$ ranges over bijections to $[|R|]$. The same proof gives
$\Delta\le\Phi(F_R)-m+O(N^2\epsilon_N)$. In particular it suffices for $f_4=l_4$ to prove $\Phi(F_R)\le m+o(N^2)$ for the selected maxima. Local replacement alone bounds individual full link covers from below, whereas this sufficient condition needs an upper bound on the sum after ordering.

\begin{proposition}[Single-vertex replacement detects independent switches]\label{prop:twins363}
For each fixed $0<t<1$ the random construction in Theorem~\ref{thm:flip362} on $[1,N]$ fails the single-vertex equality of Theorem~\ref{thm:repair363} with probability tending to one. For $t\ne1/2$ one vertex can gain $\Omega_t(N)$ edges.
\end{proposition}
\begin{proof}
With probability tending to one there is a prime above $N/2$ in each residual color. Each is compatible with every other label. If the residual color sizes differ by at least two, moving such a prime from the larger to the smaller color gains their difference minus one and preserves four-partiteness. The expected signed size difference is, up to sign,
\[
 (1-2t)\frac N3\left(2\prod_{p\in S}(1-1/p)-1\right)+O(1).
\]
The product is different from $1/2$ since its denominator is odd. The variance is $O(N)$, proving the linear assertion. At $t=1/2$ the size of one color is binomial with parameters $|R|,1/2$, so the probability of a difference at most one is $O(N^{-1/2})$ by the central binomial estimate. This last argument concerns the random construction and does not exclude deliberately balanced colorings.
\end{proof}

\subsection{The cost of ordering and exchange without an order}

Write $\rho(F)$ for the fewest edges whose deletion makes $F$ triangle-free. For every spanning $K_5$-free graph in the interval host,
\[
 \Delta\le \rho(F_R)-m+O(N^2\epsilon_N),\qquad
 \rho(F_R)\le\Phi(F_R).
\]
Indeed Theorem~\ref{thm:residual-turan-exact} applies after the deletions, and the earliest-vertex rule of Theorem~\ref{thm:repair363} gives the second inequality. The difference between the costs can persist on the scale of the limiting problem.

\begin{theorem}[A quadratic penalty for ordering]\label{thm:gap364}
For the complete four-partite graph with four parts of size $n$,
\[
 \rho=2n^2,\qquad \Phi=3n^2.
\]
For every $0<\eta<1/2$ there is a constant $c_\eta>0$ such that for all sufficiently large $N$ every interval host admits a spanning $K_5$-free subgraph with
\[
 \rho(F_R)\ge c_\eta N^2,\qquad
 \Phi(F_R)\ge(3/2-\eta)\rho(F_R).
\]
No maximality or near-optimality is asserted for these examples.
\end{theorem}
\begin{proof}
Mantel's bound allows at most $4n^2$ of the $6n^2$ edges to survive, and grouping the parts in pairs attains it. In any complete multipartite graph the cost at a vertex in an order is the sum of the later sizes of the other parts minus their maximum, taken as zero for an empty list.

An optimal order can be taken to have contiguous parts. Indeed choose one part, pick a uniformly random occurrence of it in the current order, and move all its vertices together to that occurrence without changing the relative order outside the part. Its expected total cost is unchanged. For any outside vertex the number of later vertices of the moving part has unchanged mean and the displayed cost rule is concave in this number. Thus the expected cost does not increase. A previously consolidated different part stays contiguous. Successive deterministic choices no worse than the current order prove the assertion. For four equal parts the successive block costs are $2n^2,n^2,0,0$.

Suppose $b$ edges are missing from this complete four-partite graph. In any later link an independent set meeting the three other parts in sizes $a_1\ge a_2\ge a_3$ has $a_2^2\le a_1a_2\le b$. Thus its size is at most the largest original later part outside the root part plus $2\sqrt b$. The sum of later degrees drops by exactly $b$. Taking the minimum over orders gives
\[
 \Phi\ge 3n^2-b-8n\sqrt b,\qquad 2n^2-b\le\rho\le2n^2.
\]
Isolated vertices do not change either quantity.

Fix a large constant $z\ge 3$ and take four equal groups of size
$n=\lfloor |B_z'|/4\rfloor$, where $B_z'$ consists of labels avoiding every prime through $z$. Retain only host edges between distinct groups. Then $n\sim (N/4)\prod_{p\le z}(1-1/p)$. Each missing pair shares a prime above $z$ dividing its nonzero difference. Hence
\[
 b\le\sum_{z<p<N}(N/p+1)^2\ll N^2/z.
\]
By the Mertens product estimate $b/n^2\ll(\log z)^2/z$ for sufficiently large $N$. Choose $z$ so that $b/n^2+8\sqrt b/n\le2\eta$. The preceding inequalities give both conclusions.
\end{proof}

\begin{theorem}[Simultaneous exchange for arbitrary sets of missing edges]\label{thm:exchange364}
Let $G$ be the tie-broken maximum of Theorem~\ref{thm:repair363} and $\mathcal M$ the $m$ missing host edges between $E,D,R$. For $\varnothing\ne P\subseteq\mathcal M$ form the family $\mathcal H(P)$ of residual edge sets of all copies of $K_5$ in $G+P$. Every member is the edge set of a triangle or a four-clique. Let $t(P)$ be the minimum number of residual edges meeting every member. Then
\[
 |P|+1\le t(P)\le\rho(F_R).
\]
Choose any residual triangle deletion set $Z$. For each $K_5$ in $G+\mathcal M$ mark any one of its residual edges in $Z$. Join each missing edge of this clique to its mark in a bipartite graph on $\mathcal M,Z$. Even after removing any one element of $Z$ there is a matching saturating $\mathcal M$.

In addition, for every nonempty $P$ there are at least
$\lceil(|P|+1)/3\rceil$ cliques in $G+P$ from each of which one can select a residual triangle so that the selected triangles are edge-disjoint.
\end{theorem}
\begin{proof}
The independence of $E,D$ gives at least three residual vertices, and $F_R$ is unchanged and $K_5$-free. Deleting a transversal of $\mathcal H(P)$ from $G+P$ destroys every forbidden clique. A cost below $|P|$ improves the optimum and equality improves the tie breaker. Every $Z$ is such a transversal. For each $P$ every clique in $G+P$ uses a member of $P$, so the neighborhood of $P$ in the marked graph contains a transversal of $\mathcal H(P)$. Hall's theorem applies even after one removal.

For the packing, choose one residual triangle per clique in $G+P$ and take a maximal edge-disjoint subfamily of these triangles. The union of its edges meets every chosen triangle and hence every member of $\mathcal H(P)$. This proves the bound.
\end{proof}

\begin{corollary}[A sufficient packing bound]\label{cor:packing364}
Let $\nu(P)$ be the largest number of distinct cliques in $G+P$ admitting the triangle selection of Theorem~\ref{thm:exchange364}. For the selected maximum and $m>0$,
\[
 \Delta\le 3\nu(\mathcal M)-m+O(N^2\epsilon_N)
\]
provided every residual triangle extends to a $K_5$ in $G+\mathcal M$. On $[1,N]$ this extension condition always holds.
\end{corollary}
\begin{proof}
Choose a maximum edge-disjoint family of residual triangles. Distinct members cannot extend to the same clique since two triangles on at most four vertices share an edge. Thus the packing has size at most $\nu(\mathcal M)$ and its edges meet every residual triangle. On $[1,N]$ use $2,3$ as the two additional vertices.
\end{proof}

For the same extension condition one has $t(\mathcal M)=\rho(F_R)$ if every triangle extends using one vertex each of $E,D$, as happens on $[1,N]$. The inequality $\rho(F_R)\le m+o(N^2)$ on selected maxima would suffice for equality of the limiting coefficients. The strict lower bounds from exchange allow a subquadratic gap and do not establish this upper bound.

\subsection{A factor of two and the limits of exchanges using only deletions}

Work on $I=[1,N]$. For a spanning $K_5$-free graph $G$ put
\[
 \Gamma(G)=\rho(G[R])-m(G).
\]
Since adding edges cannot decrease the triangle deletion number, $\Gamma$ is nondecreasing under edge addition. A stronger monotonicity holds when residual deletions are paid for by restored cross edges.

\begin{lemma}[Preservation of a positive deletion gap]\label{lem:preserve365}
Starting from any such $G_0$, there exists a maximal $K_5$-free graph $G$ satisfying
\[
 m(G)\le m(G_0),\qquad \Gamma(G)\ge\Gamma(G_0),
 \qquad t(P)>|P|\quad(\varnothing\ne P\subseteq\mathcal M(G)).
\]
Here $t(P)$ is defined as in Theorem~\ref{thm:exchange364}. The matching and packing conclusions there hold for $G$.
\end{lemma}
\begin{proof}
Under the first two constraints choose a graph with most edges, breaking ties by minimizing $m$. Adding an edge preserves the constraints, so no permissible addition remains. If $t(P)\le |P|$, restore $P$ and remove a minimum transversal of the activated residual cliques. The new graph is $K_5$-free. Deleting $j$ residual edges reduces $\rho$ by at most $j$, since a triangle deletion set afterwards can be augmented by these $j$ edges beforehand. Thus $\Gamma$ does not decrease, $m$ falls and the edge count does not fall, a contradiction. The matching and packing proofs use only the strict inequalities just obtained.
\end{proof}

\begin{theorem}[Sharp constant for deleting all initial edges from a residual set to $D$]\label{thm:factor365}
Suppose the missing edges between $E,D,R$ are exactly all host edges from a set $A\subseteq R$ to $D$. Then
\[
 \rho(G[R])\le 2m+O(N\log N).
\]
For every $0<\eta<1$ there is $c_\eta>0$ such that, for all sufficiently large $N$, graphs of this form exist with
\[
 m\ge c_\eta N^2,\qquad \rho(G[R])\ge(2-\eta)m.
\]
Consequently there also exist maximal $K_5$-free graphs satisfying every exchange inequality of Lemma~\ref{lem:preserve365} with
\[
 \rho(G[R])\ge(2-\eta)m,\qquad
 \Gamma(G)\ge (1-\eta)c_\eta N^2.
\]
The maximal graphs need not retain the prescribed form of the missing set.
\end{theorem}
\begin{proof}
Every residual triangle avoiding $A$ would extend using $2,3$. Delete all residual edges incident with $A$. For $a\in A$, inclusion-exclusion over divisors of $a$, all prime to six, gives
\[
 d_{H_I}(a,R)=\frac N3\frac{\varphi(a)}a+O(\tau_0(a)),\qquad
 d_{H_I}(a,D)=\frac N6\frac{\varphi(a)}a+O(\tau_0(a)),
\]
where $\tau_0$ counts positive divisors and the possible self-pair at $1$ is absorbed. Summing and using $\sum_{a\le N}\tau_0(a)\le N(1+\log N)$ proves the upper bound.

For sharpness fix a triangle-free graph $J$ on $k$ vertices with $\alpha(J)/k<\eta/8$. For completeness, in a random graph on $h$ vertices with edge probability $h^{-3/4}$ the expected triangle count is $O(h^{3/4})$, and the probability of an independent set of size $s=\lceil\eta h/16\rceil$ is at most $2^h\exp(-h^{-3/4}\binom s2)=o(1)$. For large $h$ one can therefore remove at most $h^{7/8}$ vertices to destroy all triangles and obtain the required graph.

Choose a large fixed $z$ after $J$. Put
\[
 L=\prod_{5\le p\le z}p,\qquad
 b=\tfrac13\prod_{5\le p\le z}(1-1/p),\qquad
 A=\{a\in R:L\mid a\},\qquad B=\{x\in R:(x,L)=1\},
\]
where products are over primes. Write $a_0=|A|=N/(3L)+O(1)$ and $n=\lfloor |B|/k\rfloor$, so $kn=bN+O_z(k)$. Partition $kn$ labels of $B$ into $k$ groups of size $n$, with union $B'$. Keep all host edges from $A$ to $B'$ and between groups indexed by edges of $J$, and no other residual edges. Keep every initial cross edge except those from $A$ to $D$. The residual graph is $K_4$-free and every residual triangle meets $A$. Such a triangle has no common neighbor in $D$, proving $K_5$-freeness.

Only the $bN/2+O_z(1)$ members of $D$ prime to $L$ can be adjacent in the host to $a\in A$. For either this set or $B'$, the total number of incompatible pairs with $A$ is
\[
 O\left(a_0N/z+N\log N\right).
\]
Indeed a common prime must exceed $z$, and the number of members of $A$ divisible by $p>z$ is at most $N/(Lp)$. Sum against $N/p+1$ over $p\le N$. Hence
\[
 m\le a_0(bN/2+O_z(1)),\qquad
 m\ge a_0 bN/2-O(a_0N/z+N\log N)-O_z(a_0).
\]
In particular $m\ge a_0 bN/3$ for sufficiently large fixed $z$ and then large $N$.

Take an optimal triangle deletion set. It costs at most $a_0kn$ by deleting all edges from $A$. Among the prescribed pairs between groups of $B'$ at most
\[
 U=a_0kn+C N^2/z
\]
are now absent for an absolute $C$, since host conflicts there are bounded by $\sum_{z<p\le N}(N/p)^2$. Every independent set in the surviving graph on $B'$ has size at most $\alpha(J)n+k\sqrt U$. Indeed groups contributing more than $\sqrt U$ vertices must have independent indices in $J$. The surviving neighbors of each $a\in A$ form such a set. Counting just the deletions incident with $A$ gives
\[
 \rho(G[R])\ge a_0\bigl(kn-\alpha(J)n-k\sqrt U\bigr)
                 -O(a_0N/z+N\log N).
\]
As $N$ tends to infinity and then $z$ increases, the upper limit of $k\sqrt U/(bN)$ tends to zero, since $b\asymp1/\log z$ and $L$ grows exponentially in $z$. The error divided by $a_0 bN$ likewise tends to zero. Thus one can fix $z$ and then take $N$ large enough that $\rho(G[R])\ge(1-\eta/2)a_0 bN$ with enough strict slack to absorb the rounding in the upper bound for $m$. This yields the claimed ratio and a positive $c_\eta$.

Finally apply Lemma~\ref{lem:preserve365}. The original gap is at least $(1-\eta)m(G_0)$, and $m$ can only decrease. This proves both final inequalities.
\end{proof}

\begin{example}[Forty missing edges and forty-eight deletions]\label{ex:small365}
On $[1,385]$ put $a=385$ and omit precisely the host edges from $a$ to $D$ among initial cross edges. In increasing order split the $80$ labels prime to $6a$ into sixteen consecutive groups of five. Within each group keep a cycle in the listed order, including the closing edge. Join $a$ to all eighty labels and keep no other residual edges. All cycle edges are coprime. The only residual triangles are the five triangles through $a$ in each wheel, and none can extend to a $K_5$. There are $40$ omitted edges. Each wheel requires three deletions since each edge meets at most two of its five triangles and three spokes suffice. The wheels are edge-disjoint, giving $\rho=48$.

For each omitted edge $ad$ let $q_d$ be three times the number of groups entirely prime to $d$ (each label in the group is required to be prime to $d$). The counts are
\[
\begin{array}{c|rrrrr}
 q_d&30&36&42&45&48\\ \hline
 \text{multiplicity}&3&4&4&24&5
\end{array}
\]
These counts, the cycle checks and the wheel cost are verified by \texttt{check\_factor365.py}. On restoring $ad$, every triangle in each counted wheel extends via $2,d$. Thus $t(P)\ge\max_{ad\in P}q_d$. The $j$th smallest entry of the list with multiplicities is at least $j+8$, so $t(P)\ge |P|+8$ for all nonempty $P$.
\end{example}

The examples separate the exchange conditions from global optimality as hypotheses for the proposed deletion bound. For sufficiently large fixed $z$ the asymptotic examples, including their maximal extensions from the lemma, have $m\le\delta_0 N^2$ by construction, so Corollary~\ref{cor:k5-initial-localization} excludes a positive limiting excess. In fact the starting construction has no residual edges outside $A\cup B'$, whose relative size can be made arbitrarily small by increasing $z$. The gap alone does not measure the deficit of the triangle-free graph left after deletion. More precisely, if $C_R$ is the canonical residual cut, then
\[
 \Delta=\Gamma(G)-\left[e(C_R)-\bigl(e(G[R])-\rho(G[R])\bigr)\right].
\]
Thus the remaining comparison involves both the deletion gap and the quality of the surviving triangle-free graph.

\subsection{Paying for a triangle cover through the residual deficit}

The deletion number can exceed the initial missing-edge count by a quadratic amount. We estimate the deficit of the surviving graph by allowing vertices to be omitted from the triangle-free extremal problem. The cost recovered on the boundary is exactly one half of its host weight.

\begin{lemma}[A boundary term in the residual sample]\label{lem:boundary366}
Use the weighted host of Theorem~\ref{thm:residual-turan-exact}, with $23$ empty slots of weight $t=u/23$, where $u=331776/676039$, and multiplier $\beta=23/22$ on empty pairs. Partition its vertices arbitrarily into $A,B$. If $J$ is a triangle-free subgraph on $B$ and $w_H(A,B)$ is the host weight across the partition, then
\[
 w(J)+\tfrac12 w_H(A,B)\le u(1-u).
\]
\end{lemma}
\begin{proof}
If $J$ is bipartite, extend a proper two-coloring by independent fair colors on $A$. The expected weight of the resulting host cut is at least the left side. The full sample cut bound in Theorem~\ref{thm:residual-turan-exact} applies.

Let $h$ empty slots lie in $A$, let $k=23-h$, and write $s$ for the mass of $B$. On $B$ maximize triangle-free weight, minimizing the number of empty-slot twin classes among maximizers. As in Lemma~\ref{lem:dominant-universal-mass}, nonadjacent distinct empty classes can be merged by copying one neighborhood onto the other. The distinct classes therefore form a clique and there are at most two. This argument needs no lower bound on the retained empty mass. Write $x,y$ for the two class masses, using zeros for absent classes, and $r=x+y=kt$. Write $w_0$ for ordinary edge weight before the empty-pair multiplier. Then
\[
 w(J)=w_0(J)+(\beta-1)xy,\qquad
 w_H(A,B)\le s(1-s)+(\beta-1)kh t^2.
\]
Weighted Mantel gives $w_0(J)\le s^2/4$, by taking equal-size units of rational mass and replacing each vertex by its independent set of units. Since $1-s\ge ht$ and $xy\le r^2/4$, the excess over $u(1-u)$ is at most
\begin{align*}
 F_h&=(1/2-u)^2-h^2t^2/4+(\beta-1)t^2(k^2+2kh)/4\\
    &=(1/2-u)^2+\beta t^2(23-h^2)/4 .
\end{align*}
This decreases with $h$ and $F_5<-1/10000$. It remains to consider $0\le h\le4$.

Here $2r>1-u$. If there is just one empty class, let $P$ be the nonempty vertices joined to it. Each other nonempty vertex must have neighbor mass at least $r$ in $P$, since otherwise one can join it to the empty class and delete its edges to $P$ for a strict gain. Thus any two such vertices share a neighbor and are nonadjacent. Since $P$ is independent, this is a bipartite graph.

Suppose now that $x,y>0$. Let $P,Q$ be the nonempty vertices joined to the classes of masses $x,y$, respectively, and let $U$ be those joined to neither. The sets $P,Q$ are disjoint and individually independent. A vertex in $U$ has neighbor mass at least $x$ in $P$ and at least $y$ in $Q$ by the same improvement argument. Consequently $U$ is independent since $2r>1-u$. If $U$ is empty the graph is bipartite.

Otherwise put $p=w(P)$ and $v=w(U)$, using vertex masses. In the ordinary complete weighted cut with sides consisting of the first empty class together with $Q$, and the second empty class together with $P\cup U$, at least $xy$ of the $P,Q$ weight is absent from $J$. Indeed the two sets of neighbors of any fixed vertex in $U$ cannot be joined. A further $xv$ is absent between the first empty class and $U$. The only edges of $J$ internal to the two sides are between $P$ and $U$. Hence
\[
 w_0(J)\le s^2/4-xy+v(p-x)
 \le s^2/4-t(r-t)+(1-u-r)^2/4 .
\]
Here $p+v\le1-u-y$ and each empty class has mass at least $t$. Thus the excess is at most
\[
 F_h-t(r-t)+(1-u-r)^2/4<-1/250\qquad(0\le h\le4).
\]
All numerical comparisons follow by substitution of the displayed rational constants and are checked in \texttt{check\_boundary366.py}.
\end{proof}

\begin{theorem}[Triangle-free deficit with an arbitrary omitted set]\label{thm:boundary366}
Uniformly in the interval and $A\subseteq R$, put $B=R\setminus A$. Every triangle-free $J\subseteq H_I[B]$ satisfies
\[
 e(C_R)-e(J)\ge \tfrac12 e_{H_I}(A,B)-O(N^2\epsilon_N).
\]
\end{theorem}
\begin{proof}
Draw the full sample in Theorem~\ref{thm:residual-turan-exact} before testing membership in $A$. Mark each position according to its label. The pullback of $J$ on the unmarked positions is triangle-free, since three pairwise adjacent labels are distinct. The sample host boundary dominates the pullback of actual host edges across $A,B$. Apply Lemma~\ref{lem:boundary366} and take expectations. Formula~\eqref{eq:residual-sample-transfer} applies separately to $J$ and to the host boundary graph, both extended by isolated vertices to $R$. The same factor times $u(1-u)$ gives the canonical residual density up to $O(\epsilon_N)$. This uses no independence between membership and the arithmetic types.
\end{proof}

\begin{corollary}[A sufficient vertex cover of the residual triangles]\label{cor:cover366}
For a spanning $K_5$-free $G$ let $A\subseteq R$ meet every triangle of $G[R]$. Write $d_H(a,R)$ for the residual host degree and $q_A$ for the number of missing residual host edges with at least one endpoint in $A$, counted once. Then
\[
 \Delta\le \tfrac12\sum_{a\in A}d_H(a,R)-q_A-m+O(N^2\epsilon_N).
\]
In particular the sharp coefficient $l_4$ holds on the class admitting such a set with
$\tfrac12\sum_{a\in A}d_H(a,R)\le m+q_A+o(N^2)$.
\end{corollary}
\begin{proof}
Apply Theorem~\ref{thm:boundary366} to $G[B]$. The edges removed to obtain it number $e_{H_I}(A,B)+e(H_I[A])-q_A$. Subtract the boundary credit and use $\Delta=e(G[R])-e(C_R)-m$. The canonical graph uses $A=\varnothing$.
\end{proof}

\begin{theorem}[All omissions concentrated between a residual set and the odd multiples of three]\label{thm:factor366}
On $[1,N]$ suppose that for some $A\subseteq R$ all host edges from $A$ to $D$ are missing and that every residual triangle meets $A$. Additional omissions are allowed. Then
\[
 \Delta\le -q_A-\bigl(m-e_{H_I}(A,D)\bigr)+O(N^2\epsilon_N).
\]
In particular this proves the sharp limiting coefficient for the entire prescribed missing-set class in Theorem~\ref{thm:factor365}, without a size restriction on $A$.
\end{theorem}
\begin{proof}
The divisor sums in Theorem~\ref{thm:factor365} give
$\frac12\sum_{a\in A}d_H(a,R)=e_{H_I}(A,D)+O(N\log N)$.
Apply Corollary~\ref{cor:cover366}. In the prescribed class any residual triangle disjoint from $A$ would extend via $2,3$.
\end{proof}

Equivalently, on this class the deficit $e(C_R)-e(G[R])+\rho(G[R])$ absorbs the deletion gap $\rho(G[R])-m$ up to $O(N^2\epsilon_N)$.

\subsection{Covers from common neighborhoods with two prime cutoffs}

Put $n=N/3$, $\mu=m/n^2$, and write $d_G(x,R)$ and $d_H(x,R)$ for degrees in the residual graph and residual host. For $\sigma\ge0$ put
\[
 L_\sigma=\sum_{x\in R}
 \left(d_G(x,R)-\tfrac12d_H(x,R)-\sigma n\right)_+.
\]
This permits exceptions to a pointwise degree bound. For example $o(N)$ exceptional vertices contribute $o(N^2)$.

\begin{lemma}[Cost in terms of the cover size]\label{lem:cost367}
If $A\subseteq R$ meets every residual triangle and $a=|A|/n$, then
\[
 \frac{\Delta}{n^2}\le \sigma a+\frac{a^2}{2}-\mu+
 \frac{L_\sigma}{n^2}+O(\epsilon_N).
\]
\end{lemma}
\begin{proof}
Let $Q$ consist of the missing residual host edges. Since
$q_A=\sum_{x\in A}d_Q(x)-e(Q[A])$, the cost before subtracting $m$ in Corollary~\ref{cor:cover366} is exactly
\[
 \sum_{x\in A}\bigl(d_G(x,R)-\tfrac12d_H(x,R)\bigr)+e(Q[A]).
\]
Bound the last term by $\binom{|A|}{2}$.
\end{proof}

\begin{lemma}[Two cutoffs for a common neighborhood]\label{lem:anchors367}
Fix $5\le z\le y$. Write
\[
 b(v)=\prod_{5\le p\le v}(1-1/p),\qquad T(v)=\sum_{p>v}p^{-2},
\]
over primes. Choose positive constants $d\le b(z)/2$, $e\le b(y)$ with $d\le e$, and upper bounds $t\ge T(z)$, $u\ge T(y)$ with $u<1$. Put
\[
 a_0(\mu)=\frac{\mu/d+t+u}{1-u}.
\]
If $a_0(\mu)\le e-\delta$ for fixed $\delta>0$, then some edge of $G$ between $D$ and $E_0$ has common neighborhood in $R$ whose complement in $R$ has size at most $(a_0(\mu)+o(1))n$. The error is uniform in the interval start and the graph.
\end{lemma}
\begin{proof}
From $D$ take the labels avoiding all primes from $5$ through $z$, and from $E_0$ those avoiding all primes from $5$ through $y$. Their sizes are $(d'+o(1))n,(e'+o(1))n$ with $d'=b(z)/2$, $e'=b(y)$ by periodicity. Draw independent uniform labels $v,w$ from these respective sets.

The probability that $v,w$ fail to be coprime is at most $u+o(1)$. For a further independent uniform $x\in R$ the corresponding bounds for $v,x$ and $w,x$ are $t+o(1),u+o(1)$. Indeed the classes exclude common factors through the applicable cutoff. For each fixed larger prime the two divisibility probabilities tend to $1/p$ independently. Beyond any fixed $K>y$ the number of conflicting pairs is at most $\sum_{K<p<N}(N/p+1)^2\ll N^2/K$, since the classes are disjoint. Division by the class sizes and then passage to large $K$ proves the estimates.

Let $\theta$ be the number of missing host edges between the two restricted sets divided by $n^2$. The probability of $vw\in E(G)$ is at least $1-u-\theta/(de)-o(1)$. The expected number of residual labels outside their common neighborhood divided by $n$ is at most
\[
 t+u+\frac{\mu-\theta}{d}+o(1).
\]
Indeed each missing incidence to $R$ in either set is charged at most $1/((d-o(1))n)$ before normalization, and the $\theta n^2$ pairs already reserved cannot be such incidences. The lower bound for the edge probability is bounded away from zero since $\theta\le\mu$ and $a_0\le e-\delta$. Conditioning on an edge, the mean normalized complement size is at most
\[
 \frac{t+u+(\mu-\theta)/d}{1-u-\theta/(de)}+o(1)
 \le a_0(\mu)+o(1),
\]
where the last comparison follows from $a_0(\mu)\le e$. This proves existence.
\end{proof}

\begin{theorem}[A degree restriction on a positive excess]\label{thm:degree367}
For spanning $K_5$-free interval graphs with $\mu\ge1/2500$,
\[
 \Delta\le L_{3/25}-\frac{n^2}{250000}+o(n^2).
\]
Consequently the sharp coefficient $l_4$ holds on sequences for which every limit point of $\mu$ belongs to $\{0\}\cup[1/2500,\infty)$ and $L_{3/25}=o(n^2)$ along every subsequence with positive limiting $\mu$. In particular, if $\liminf\Delta/n^2>0$, then at every sufficiently large index either $\mu<1/2500$ or a positive proportion of the residual vertices satisfy
\[
 d_G(x,R)>\tfrac12d_H(x,R)+\tfrac3{25}n .
\]
\end{theorem}
\begin{proof}
For the range $1/2500\le\mu\le 3/50$ use the following rational data. The last four columns are in units of $10^{-6}$.
\[
\begin{array}{c|rr|rrrr}
 \mu &z&y&d&e&t&u\\ \hline
 {}[1/2500,1/200]&313&10007&144700&182600&469&20\\
 {}[1/200,1/40]&47&1009&208000&242600&3890&136\\
 {}[1/40,3/50]&13&313&287700&289500&16560&469
\end{array}
\]
Each row satisfies the prime bounds of Lemma~\ref{lem:anchors367} and
\[
 a_0(\mu)<e-1/20,\qquad
 \mu-\tfrac3{25}a_0(\mu)-\tfrac12 a_0(\mu)^2>1/250000.
\]
For the first comparison use monotonicity, and for the second use concavity in $\mu$ to check just the endpoints. The program \texttt{check\_anchors367.py} checks the products and endpoint comparisons with integers and rational arithmetic. It rounds each reciprocal prime square upwards in units of $10^{-15}$ through $100000$ and adds $1/100000$ for the remaining tail.

The common neighborhood of an edge induces a triangle-free graph. Its residual complement therefore meets every residual triangle. Apply Lemma~\ref{lem:cost367} with $\sigma=3/25$ and the cover supplied by Lemma~\ref{lem:anchors367}.

For $\mu\ge3/50$ sum the degree bound defining $L_{3/25}$ to obtain
\[
 e(G[R])\le\tfrac12e(H_I[R])+\tfrac3{50}n^2+\tfrac12L_{3/25}+O(n).
\]
The residual host has at most $(12/25+o(1))n^2$ edges by excluding pairs of multiples of five. By Theorem~\ref{thm:residual-turan-exact},
$e(C_R)/n^2\to9(A_S-B_S)/\pi^2>49/200$, using $\pi<22/7$. Subtracting $m+e(C_R)$ proves the stronger bound $\Delta\le L_{3/25}/2-n^2/200+o(n^2)$.

For the sequence assertion take convergent subsequences of $\mu$. At a positive limit in the stated range the strict comparisons persist under $o(1)$ endpoint perturbations. At limit zero use Corollary~\ref{cor:k5-initial-localization}. The canonical construction attains the coefficient and has $\mu=0$. Finally each summand of $L_{3/25}$ is at most $n+O(1)$, giving the asserted positive proportion.
\end{proof}

\subsection{High residual degrees with many triangles at the same center}

A high degree in Theorem~\ref{thm:degree367} can occur even in the canonical cut. For example, consider residual labels divisible by all primes in $S$. Their density in $R$ tends to $1/\prod_{p\in S}p>0$. Every residual host neighbor avoids $S$, so the canonical residual degree equals the residual host degree. Averaged over these labels the latter degree divided by $n$ tends to
\[
 b(23)\prod_{p>23}(1-p^{-2})>0.48
\]
by fixed-prime counting and the large-prime pair estimate, using $T(23)<0.009$. Thus a positive proportion have degree above $0.24n$, yet their links are edgeless. We next exclude this phenomenon as the sole source of large degrees in a counterexample.

Write $c_x=d_G(x,R)-d_H(x,R)/2$, and let $\tau_x$ be the vertex cover number of the graph induced by the residual neighbors of $x$. For a set $A$ meeting all residual triangles put $a=|A|/n$.

\begin{lemma}[Two choices at each center]\label{lem:hybrid368}
For every such $A$ and every $\sigma\ge0$,
\begin{align*}
 \Delta+m
 &\le\sum_{x\in A}\min\{\tau_x,c_x+an/2\}+O(n^2\epsilon_N)\\
 &\le n^2(\sigma a+a^2/2)+
 \sum_{x\in A}\left(\min\{c_x-\sigma n,\tau_x-(\sigma+a/2)n\}\right)_+
 +O(n^2\epsilon_N).
\end{align*}
\end{lemma}
\begin{proof}
Split $A$ into $U,V$. In $R\setminus U$, for each $x\in V$ delete its edges to a minimum vertex cover of its original residual link, ignoring edges already absent. Any surviving triangle would meet $V$ and would have lost an edge there. Theorem~\ref{thm:boundary366} applied with omitted set $U$ now gives
\[
 \Delta+m\le\sum_{x\in V}\tau_x+\sum_{x\in U}c_x+e(Q[U])+O(n^2\epsilon_N),
\]
where $Q$ is the graph of missing residual host edges, as in Lemma~\ref{lem:cost367}. Since $e(Q[U])\le |U|an/2$, the choice can be made separately for every center. Subtracting the common allowance $(\sigma+a/2)n$ proves the second inequality.
\end{proof}

\begin{theorem}[Simultaneous degree and link obstruction at every positive density]\label{thm:links368}
Suppose $\mu\to\lambda>0$ and $\liminf\Delta/n^2>0$. Then $\lambda<13/100$. Define
\[
 s(\lambda)=
 \begin{cases}
 (3/50)(2500\lambda)^{1/3},&0<\lambda<1/2500,\\
 3/25,&1/2500\le\lambda<13/100.
 \end{cases}
\]
There is an edge between $D$ and $E_0$ whose residual common neighborhood has complement $A$ with the following property. For $\gg_\lambda n$ distinct $x\in A$ both
\[
 c_x>s(\lambda)n,\qquad \tau_x>(s(\lambda)+a/2)n
\]
hold. Each of these vertices is the center of more than $(s(\lambda)+a/2)n/2$ residual triangles disjoint outside the center.
\end{theorem}
\begin{proof}
The residual graph is $K_5$-free, so its edge count is at most $3n^2/8+O(n)$ by Tur\'an's theorem. The lower bound $e(C_R)/n^2>49/200$ for large $N$ from Theorem~\ref{thm:degree367} gives the restriction on $\lambda$.

It suffices to obtain the indicated common neighborhood with
\[
 s(\lambda)a+a^2/2\le\lambda-\gamma_\lambda+o(1)
\]
for some $\gamma_\lambda>0$. Indeed its complement meets every residual triangle. By Lemma~\ref{lem:hybrid368} the positive parts then sum to at least $(\gamma_\lambda-o(1))n^2$, and each is at most $n+O(1)$. The endpoints of a maximal matching cover the link, proving the triangle assertion.

For $1/2500\le\lambda\le3/50$ use the three rows in Theorem~\ref{thm:degree367} with the row selected at the limit. For $3/50\le\lambda\le13/100$ use the additional row
\[
 (z,y,d,e,t,u)=(5,31,0.4,0.458,0.05115,0.00621).
\]
The bounds of Lemma~\ref{lem:anchors367} hold, $a_0(\lambda)<e-1/20$ and $\lambda-(3/25)a_0(\lambda)-a_0(\lambda)^2/2>1/250000$ by the same endpoint check. These strict estimates allow $o(1)$ perturbations.

For smaller positive $\lambda$ put $v=(2500\lambda)^{1/3}$ and $z=y=\lceil1/\lambda\rceil$. We claim $b(z)\ge v/5$. In fact $b(2500)>0.214$. For $z\ge2500$,
\[
 \log\frac{b(2500)}{b(z)}
 \le\sum_{2500<p\le z}\frac1{p-1}
 \le \frac13\log(z/2500)+0.002.
\]
For the last comparison, in each of the two reduced residue classes modulo six bound the first term by $1/2500$ and subsequent terms by integrating $1/(x-1)$ over the preceding interval of length six and dividing by six. This gives at most $2/2500+\log((z-1)/2500)/3$ when both classes occur, with the same bound for $z\ge2501$ when only one occurs. Since $z\le(1+1/2500)/\lambda$, the claim follows. Take $d=v/10$, $e=v/5$ and $t=u=\lambda$, using $T(z)\le1/z$. Then
\[
 a_0(\lambda)\le13\lambda/v<e-1/20\cdot v,\qquad
 s(\lambda)a_0(\lambda)+a_0(\lambda)^2/2
 \le(0.78+169/5000)\lambda.
\]
The margin in Lemma~\ref{lem:anchors367} is fixed for each fixed $\lambda$. This finishes the proof.
\end{proof}

\begin{corollary}[A sufficient condition in terms of high-degree links]\label{cor:links368}
The sharp coefficient $l_4$ holds on sequences for which, along every subsequence with $\mu\to\lambda\in(0,13/100)$, only $o(n)$ residual vertices have both $c_x>s(\lambda)n$ and $\tau_x>s(\lambda)n$.
\end{corollary}
\begin{proof}
If a positive limiting excess were possible, pass to a subsequence on which $\mu$ converges. Limit zero is excluded by Corollary~\ref{cor:k5-initial-localization}. Theorem~\ref{thm:links368} excludes every other limit. The canonical graph attains the coefficient.
\end{proof}

\begin{proposition}[Restrictions on the external neighbors of a center]\label{prop:external368}
For $b>0$ form a bipartite graph $J_b$ of those edges of $G$ between $D$ and $E_0$ missing fewer than $bn$ residual vertices from their common neighborhood. If $\tau_x\ge bn$, then the nonneighbors of $x$ in $D\cup E_0$ cover $J_b$. In particular, if $I_x$ is the set of host neighbors of $x$ in these two classes, then $m_x$ is at least the maximum matching size of $J_b[I_x]$.
\end{proposition}
\begin{proof}
If $x$ sees both ends of such an edge, it lies in its triangle-free common neighborhood. Its residual link must therefore have every edge incident to the complement of that neighborhood, contradicting $\tau_x\ge bn$. Each matching edge in the restriction forces a different missing host incidence.
\end{proof}

\subsection{Simultaneous matching charges at high-degree centers}

The same external matching may certify a separate cost at each of many centers. We quantify the loss from host incompatibility before summing those costs. Keep $n=N/3$, $\mu=m/n^2$, and the notation $J_b,I_x,m_x$ of Proposition~\ref{prop:external368}. Write $\nu$ for maximum matching size.

\begin{lemma}[A matching estimate with two prime cutoffs]\label{lem:matching369}
Use the parameters $z,y,d,e,t,u$ of Lemma~\ref{lem:anchors367}, without its hypothesis on $a_0$. Let $0<b\le e$, put $Y=(\log N)/2$, and set
\[
 r_x=\sum_{\substack{z<p\le Y\\p\mid x}}\frac1p+
     \sum_{\substack{y<p\le Y\\p\mid x}}\frac1p.
\]
Outside a set of $o(n)$ residual vertices, uniformly in $x$,
\[
 \frac{\nu(J_b[I_x])}{n}\ge
 d\left(1-u-r_x-\frac{t+u+\mu/d}{b}\right)-o(1).
\]
For fixed integer $j\ge1$ and $r>(j-1)w$, where $w=\max(1/z,2/y)$,
\[
 \limsup\frac{|\{x\in R:r_x\ge r\}|}{n}
 \le \frac{(t+u)^j}{\prod_{i=0}^{j-1}(r-iw)}.
\]
\end{lemma}
\begin{proof}
Draw the two restricted external labels independently as in Lemma~\ref{lem:anchors367}, with $\theta n^2$ missing host edges between the restricted sets. The probability of failing to draw a graph edge is at most $u+\theta/(de)+o(1)$. By Markov's inequality the probability that the residual complement has size at least $bn$ is at most
\[
 (t+u+(\mu-\theta)/d)/b+o(1).
\]
The total coefficient of $\theta$ is nonpositive since $b\le e$.

The probability that at least one label is incompatible with a fixed $x$ at a prime through $Y$ is at most $r_x+o(1)$, by periodic counting with the fixed cutoffs (the errors sum to $O_{z,y}(Y/N)$). Above $Y$ the total number of incompatible external-residual pairs is $O(N^2/Y)$ by summing $(N/p+1)^2$ up to $N$. Thus outside $o(n)$ choices of $x$ the additional probability is $o(1)$. The remaining pairs give edges of $J_b[I_x]$. By the bipartite matching theorem the matching number equals minimum vertex cover size. Each vertex covers at most the reciprocal of the smaller restricted set size in probability mass. This gives the first inequality.

For the second bound combine both occurrences of the same prime into one weight $w_p\le w$. For a given label, sum products of the weights of ordered $j$-tuples of distinct contributing primes. On $r_x\ge r$, successive choices give a lower bound $\prod_{i=0}^{j-1}(r-iw)$. The average is at most $(\sum_p w_p/p)^j+o(1)$ by counting divisibility by the product of the selected primes in $R$; the total rounding error is $O_j(Y^j/N)$. Now $\sum_p w_p/p\le t+u$.
\end{proof}

\begin{theorem}[A positive fraction of the missing edges at forced centers]\label{thm:charges369}
Suppose $\mu\to\lambda$ with $0<\lambda\le1/25$ and $\liminf\Delta/n^2>0$. There is a set $X$ of at least $0.018\lambda n$ residual vertices such that every $x\in X$ satisfies
\[
 c_x>s(\lambda)n,\qquad \tau_x>s(\lambda)n,\qquad
 m_x\ge \nu(J_b[I_x])\ge f(\lambda)n
\]
for a common $b>0$ specified below, with
\[
 f(\lambda)=
 \begin{cases}
 0.08(2500\lambda)^{1/3},&0<\lambda<1/2500,\\
 0.14,&1/2500\le\lambda\le1/200,\\
 0.05,&1/200<\lambda\le1/40,\\
 0.012,&1/40<\lambda\le1/25 .
 \end{cases}
\]
In particular the missing edges from $X$ to $E\cup D$ account for at least $(0.018 f(\lambda)-o(1))m$ distinct edges.
\end{theorem}
\begin{proof}
For $\lambda\ge1/2500$ choose the first applicable row in Theorem~\ref{thm:degree367}. Denote its value $a_0(\lambda)$ by $a_*$. For smaller $\lambda$ put $v=(2500\lambda)^{1/3}$ and $a_*=13\lambda/v$ as in Theorem~\ref{thm:links368}. In both cases there is a residual triangle cover $A$ of size $an$ with $a\le a_*+o(1)$. Set
\[
 B=0.99\lambda/a_*.
\]
We have $B-a_*/2>s(\lambda)$. In the small range this follows from $B=0.99v/13$ and $a_*/2=13v^2/5000$. In each other row $B-a_*/2$ is concave in $\lambda$ and the endpoints suffice.

By Lemma~\ref{lem:hybrid368}, with $p_x=\min\{\tau_x,c_x+an/2\}$, we have
\[
 \sum_{x\in A}(p_x-Bn)_+\ge (0.01\lambda-o(1))n^2.
\]
Indeed $aB\le0.99\lambda+o(1)$. Each positive part is at most $n/2+o(n)$ since $c_x\le d_H(x,R)/2$ and $B>a_*/2$. Thus at least $(0.02\lambda-o(1))n$ centers satisfy $\tau_x>Bn$ and $c_x>s(\lambda)n$.

For $\lambda\ge1/2500$ apply Lemma~\ref{lem:matching369} with the fixed matching parameters
\[
 (z,y,d,e,t,u)=(47,1009,0.208,0.2426,0.00389,0.000136),
 \qquad b=\min(B,0.24).
\]
The matching cutoffs are independent of those used to construct $A$. With $r=0.12$ and $j=6$ the exceptional proportion is less than $2\cdot10^{-7}$, hence less than $0.001\lambda$. For the other vertices the matching lower bound before the $o(1)$ error is at least
\[
 d\left(1-u-0.12-\frac{t+u+\lambda/d}{\min(B,0.24)}\right)> f(\lambda).
\]
To check the last comparison on each row, the quotient using $B$ is a positive constant times $(t+u+\lambda/d)a_*/\lambda$, a convex function since $a_*$ is affine with positive coefficients. The quotient using $0.24$ is affine. Their maximum is convex, so the endpoint comparisons in \texttt{check\_charges369.py} suffice.

For $0<\lambda<1/2500$ take the small-density cutoffs of Theorem~\ref{thm:links368}, with $d=v/10$, $e=v/5$, $t=u=\lambda$ and $b=B$. Here $w\le2\lambda$. For $r=0.12$ and $j=3$ the exceptional proportion is at most
\[
 \frac{8\lambda^3}{0.12(0.12-2\lambda)(0.12-4\lambda)}
 <0.001\lambda .
\]
Also $(2\lambda+\lambda/d)/B\le156/(2500\cdot0.99)$, so the matching bound exceeds $0.08v$ before the vanishing error. All parameters are fixed at the limiting density.

Discarding the exceptional vertices leaves the stated number of centers for large $N$. Since $b\le B$, Proposition~\ref{prop:external368} applies at each remaining center. Even if the same external edge is used in different matchings, the missing incidences certified at distinct residual vertices are different edges. Summation proves the result.
\end{proof}

The lower bound counts only missing incidences at the selected centers. It does not yet pay for their full contribution in Lemma~\ref{lem:hybrid368}. In the range $1/25<\lambda<13/100$ the simultaneous degree and link conclusion of Theorem~\ref{thm:links368} continues to apply.

\subsection{Reserving the missing incidences before choosing the cover}

For positive $\sigma,b$ let
\[
 X=\{x\in R:c_x>\sigma n,\ \tau_x>bn\},\qquad
 M_X=\sum_{x\in X}m_x,\qquad \xi=M_X/n^2.
\]
These incidences are distinct. We first set aside $X$ and then construct a triangle cover in its complement. This allows the density used in the common neighborhood bound to decrease from $\mu$ to $\mu-\xi$.

\begin{lemma}[A cover outside the selected centers]\label{lem:reserve370}
Use the parameters of Lemma~\ref{lem:anchors367} and put
\[
 a(s)=\frac{s/d+t+u}{1-u},\qquad w=d(1-u).
\]
Suppose $a(\mu)\le e-\delta$ with fixed $\delta>0$ and $b\ge\sigma+a(\mu)/2-o(1)$. Then
\[
 \frac{\Delta}{n^2}+\mu
 \le b\,a(\mu)-\frac{b}{w}\xi+
 \frac1{n^2}\sum_{x\in X}\min\{\tau_x,d_H(x,R)/2\}+o(1).
\]
\end{lemma}
\begin{proof}
In the two draws of Lemma~\ref{lem:anchors367}, count the complement of the common neighborhood only in $R\setminus X$. The normalized expected count is at most
$t+u+(\mu-\xi-\theta)/d+o(1)$, since the $\theta n^2$ missing edges between the restricted sets and the $M_X$ missing incidences are disjoint and neither contributes. The probability of an edge is unchanged. The same division as in that lemma, with $a(\mu-\xi)\le a(\mu)$, gives a set $Y'\subseteq R\setminus X$ meeting every triangle there and satisfying
\[
 |Y'|/n\le a(\mu-\xi)+o(1)=a(\mu)-\xi/w+o(1).
\]
Thus $X\cup Y'$ meets all residual triangles.

Apply the split in the proof of Lemma~\ref{lem:hybrid368}. At each center in $X$ choose link deletion if $\tau_x\le d_H(x,R)/2$ and otherwise omit the vertex. In $Y'$ choose link deletion if $\tau_x\le bn$ and otherwise omit the vertex, in which case $c_x\le\sigma n$. Write $U_X,U_Y$ for the two omitted subsets. In the missing-edge correction $e(Q[U_X\cup U_Y])$ assign every edge touching $U_X$ to one such endpoint. The amount assigned to $x\in U_X$ is at most $d_H(x,R)-d_G(x,R)$, so its total cost including $c_x$ is at most $d_H(x,R)/2$. The remaining correction is at most $|U_Y||Y'|/2$. Hence all of $Y'$ costs at most $(b+o(1))n|Y'|$. Substitution proves the estimate.
\end{proof}

\begin{theorem}[Concentration of missing cross edges]\label{thm:concentration370}
Suppose $\mu\to\lambda\in(0,1/25]$ and $\liminf\Delta/n^2>0$. Let $P_\sigma$ denote the proportion of the $m$ missing initial cross edges incident to a residual vertex with both $c_x>\sigma n$ and $\tau_x>\sigma n$. The following are lower bounds for $\liminf P_\sigma$, with endpoints included in each row.
\[
\begin{array}{c|rr}
 10^6\lambda &\sigma=0.06&\sigma=0.12\\ \hline
 {}[400,500]&0.20&0.004\\
 {}[500,1000]&0.20&0.018\\
 {}[1000,5000]&0.20&0.037\\
 {}[5000,10000]&0.17&0.081\\
 {}[10000,15000]&0.137&0.076\\
 {}[15000,20000]&0.090&0.063\\
 {}[20000,25000]&0.052&0.047\\
 {}[25000,30000]&0.027&0.027\\
 {}[30000,35000]&0.011&0.011\\
 {}[35000,40000]&0.0026&0.0026
\end{array}
\]
For $0<\lambda<1/2500$, put $v=(2500\lambda)^{1/3}$. Then
\[
 \liminf P_{0.03v}\ge0.083v,\qquad
 \liminf P_{0.06v}\ge0.028v .
\]
\end{theorem}
\begin{proof}
First consider the table. Fix a subinterval $[l,h]$ of limiting densities in one row. For matching use the parameters of Theorem~\ref{thm:charges369} at cutoffs $47,1009$. Define
\[
 q=0.24,\qquad
 F(s)=0.208(1-0.12-0.000136)
       -\frac{0.208(0.00389+0.000136)+h}{s},
 \qquad K=\frac{1}{2F(q)}.
\]
Here $F(q)>0$. For the cover choose one of the first three rows of Theorem~\ref{thm:degree367}, using the notation $a,w$ of Lemma~\ref{lem:reserve370}. Choose $b$ such that
\[
 a(h)<e,\qquad \sigma+a(h)/2\le b\le q,\qquad KF(b)\ge b .
\]
We claim that outside at most $(2\cdot10^{-7}+o(1))n$ exceptions each $x\in X$ satisfies
\[
 \min\{\tau_x,d_H(x,R)/2\}\le K m_x+o(n).
\]
Indeed Lemma~\ref{lem:matching369} with $r=0.12,j=6$ and Proposition~\ref{prop:external368} give $m_x/n\ge F(s)-o(1)$ for $s=\min(q,\tau_x/n)$. The estimate is uniform for $s\in[b,q]$ since the only threshold-dependent error in the matching proof is divided by $s\ge b$ and the exceptional set is independent of $s$. By concavity $KF(s)\ge s$ throughout $[b,q]$, since $KF(q)=1/2$. At $s=q$ use $d_H(x,R)\le n+O(1)$, proving the claim also for links larger than $qn$.

Each exception costs at most $n/2+O(1)$. With $K>b/w$, Lemma~\ref{lem:reserve370} therefore yields
\[
 \liminf P_\sigma\ge
 \frac{l-b\,a(h)-10^{-7}}{h(K-b/w)}
\]
whenever the numerator is positive. Here $X$ is contained in the set counted by $P_\sigma$, and the negative term $-b\xi/w$ removes the reserved incidences from the second cover estimate.

For reproducibility, \texttt{check\_reserve370.py} divides the first two rows into intervals of length $10^{-6}$ and the others into intervals of length $10^{-5}$. For each threshold and each interval it tries the three cover rows, discarding $a(h)>d$ or $\sigma+a(h)/2>q$. Start with $b=\sigma+a(h)/2$. If $KF(b)<b$, bisect $[b,q]$ ten times, keeping the endpoint satisfying the inequality on the right, then use that endpoint. The program checks feasibility and the displayed lower bound by rational arithmetic. The comparisons use both endpoints of each interval, so the certificate covers the continuum.

For the smaller densities use $z=y=\lceil1/\lambda\rceil$, $d=v/10$, $e=v/5$ and $t=u=\lambda$ for both estimates as in Theorem~\ref{thm:links368}. Then $a(\lambda)\le13\lambda/v$. Take $b=0.033v$ or $0.063v$ respectively, so $b\ge\sigma+a(\lambda)/2$. By the small-density exceptional-set estimate in Theorem~\ref{thm:charges369}, fewer than $(0.001\lambda+o(1))n$ vertices need be excluded. At the other centers in $X$ the matching lower bound divided by $n$ is at least
\[
 \frac v{10}\left(1-0.12-\lambda-\frac{2\lambda+10\lambda/v}{b}\right)-o(1).
\]
This exceeds $fv$ for $f=0.073,0.08$ respectively, since $(2\lambda+10\lambda/v)/b\le12/(2500(b/v))$. Using the cost bound $n/2+O(1)$ per center in Lemma~\ref{lem:reserve370} and dropping the nonpositive correction gives
\[
 \liminf P_\sigma\ge 2fv(1-13b/v-0.0005).
\]
This proves both claims.
\end{proof}

Since the two sets of centers in each row are nested, the percentages cannot be added. Any sequence violating a stated necessary lower bound at its limiting density cannot have a positive lower limit of the normalized excess. The argument does not exclude the simultaneous concentration of the required incidences.

\subsection{Conditioning both external vertices on the center}

Write $h_x=d_H(x,R)/n$ and $p_x=\min(\tau_x/n,h_x/2)$. The latter is the normalized cost used for reserved centers in Lemma~\ref{lem:reserve370}. We use the arithmetic of the host neighborhood of a single center both to select external vertices and to estimate the number of neighbors they can miss.

\begin{lemma}[A charge depending on the cost at the center]\label{lem:conditional371}
For any fixed $\delta>0$, outside $o(n)$ residual labels, uniformly for $p_x\ge\delta$,
\[
 \frac{m_x}{n}\ge 0.786 p_x-\frac{\mu}{p_x}-o(1).
\]
The exceptional set may depend on $\delta$.
\end{lemma}
\begin{proof}
Fix $x$, abbreviate $h=h_x$, $p=p_x$, and write $r=h/p\ge2$. Choose fixed cutoffs $3\le z\le y$ and put $d=b(z)/2$, $e=b(y)$, $t=T(z)$, $u=T(y)$, with $b(3)=1$. We require $e\ge d$ and $er\ge1$. Draw $v,w$ independently from the labels in $D,E_0$ respectively that are coprime to $x$ and avoid primes from five through $z,y$ respectively.

We give the counting details since $x$ varies with $N$. Up to $Y=(\log N)/2$ let $H_x$ be the product of $1-1/\ell$ over primes $\ell\ge5$ dividing $x$ in this range. Complete periods modulo the primorial through $Y$ give $H_x n+o(n)$ truncated residual neighbors, uniformly in the mask of $x$. The two truncated pools have sizes at least $dH_x n-o(n)$ and $eH_x n-o(n)$ since overlapping forbidden primes are imposed only once. The total number of distinct label pairs sharing a prime above $Y$ is $O(N^2/Y)$ by the difference bound. Discarding $o(n)$ centers makes every pool and the residual neighborhood change by $o(n)$ uniformly, so $H_x=h+o(1)$. The pool sizes are therefore at least $(dh-o(1))n,(eh-o(1))n$.

Within each truncated pool or truncated residual neighborhood, divisibility by a fixed prime above three has probability zero if forbidden and otherwise $1/\ell+o(1)$, by the same periods. For independent draws from two such sets the contribution of conflicts above a fixed $K>y$ is $O_{\delta,z,y}(1/K)+o(1)$ by counting all distinct pairs and allowing coincident draws separately. Thus the probability that $v,w$ are incompatible is at most $u+o(1)$. The expected number of host incompatibilities of $v,w$ with labels in $N_H(x)\cap R$, counted with multiplicity, is at most $hn(t+u)+o(n)$.

Write $\theta n^2$ for missing host edges between the two pools. The probability of missing a graph edge from $x$ to either draw is at most $m_x/(dhn)+o(1)$. Failure of the edge $vw$ costs at most $u+\theta/(deh^2)+o(1)$ in probability. When all three edges are present, the common neighbors of $v,w$ inside the residual link of $x$ are independent, so at least $pn$ vertices of that link fail one or both external adjacencies. The expected number of such failures, counting over all draws, is at most
\[
 n\left(h(t+u)+\frac{\mu-\theta}{dh}\right)+o(n).
\]
Here the pool-to-residual missing edges are disjoint from the pool-to-pool omissions. Combining the estimates gives
\[
 \frac{m_x}{n}\ge dh(1-u-r(t+u))-\frac{\mu}{p}
       +\theta\left(\frac1p-\frac1{eh}\right)-o(1).
\]
The coefficient of $\theta$ is nonnegative. It remains to make $dr(1-u-r(t+u))\ge0.786$.

For $2\le r\le7$ take $(z,y)=(3,19)$, and for $7<r\le25$ take $(19,19)$. Use $b(19)>0.513$, $T(3)<0.09115$, $T(19)<0.01033$. Concavity in $r$ reduces both checks to the endpoints. For $r>25$ take $z=y=\lceil5r\rceil$. The product over all odd integers from five through the largest odd integer at most $z$ is a lower bound for $b(z)$, and $(1-1/j)^2\ge(j-2)/j$ gives $b(z)\ge\sqrt{3/z}$. Also $t=u\le1/(5r)$. Consequently
\[
 dr(1-u-r(t+u))\ge
 \frac r2\sqrt{\frac3{5r+1}}\left(\frac35-\frac1{5r}\right)>0.786 .
\]
The required $er\ge1$ holds in all cases. Only finitely many cutoffs occur for fixed $\delta$, giving uniform errors.
\end{proof}

\begin{theorem}[Concentration after conditioning on the center]\label{thm:concentration371}
Under the hypotheses of Theorem~\ref{thm:concentration370}, the following are lower bounds for $\liminf P_\sigma$.
\[
\begin{array}{c|rr}
 10^6\lambda&\sigma=0.06&\sigma=0.12\\ \hline
 {}[400,500]&0.53&0.016\\
 {}[500,1000]&0.55&0.070\\
 {}[1000,5000]&0.50&0.145\\
 {}[5000,10000]&0.41&0.229\\
 {}[10000,15000]&0.237&0.189\\
 {}[15000,20000]&0.122&0.122\\
 {}[20000,25000]&0.061&0.061\\
 {}[25000,30000]&0.019&0.019\\
 {}[30000,35000]&0.0076&0.0076\\
 {}[35000,40000]&0.0035&0.0035
\end{array}
\]
For $0<\lambda<1/2500$ and $v=(2500\lambda)^{1/3}$ one has
$\liminf P_{0.04v}\ge0.30$ and $\liminf P_{0.06v}\ge0.21$.
\end{theorem}
\begin{proof}
Use $X,\xi,a,w$ from Lemma~\ref{lem:reserve370}. For a closed interval $[l,h]$ containing $\lambda$ in the table, retain $q=0.24$ and $F$ from Theorem~\ref{thm:concentration370}, evaluated at the upper endpoint $h$. Choose $q\le P\le1/2$ and $K$ such that
\[
 0.786 P^2>h,\qquad K\ge\max\left\{\frac{P}{F(q)},\frac1{0.786-h/P^2}\right\}.
\]
As before require $a(h)<e$, $\sigma+a(h)/2\le b\le q$, $KF(b)\ge b$, and $K>b/w$.

For $x\in X$ with $p_x\ge P$, Lemma~\ref{lem:conditional371} gives $p_x\le K m_x/n+o(1)$ outside $o(n)$ exceptions. For $p_x<P$ and $\tau_x/n\ge q$, the matching estimate at $q$ pays for $P$. For $\tau_x/n<q$, concavity gives $KF(s)\ge s$ for $b\le s\le q$. As before the matching estimate excludes at most $(2\cdot10^{-7}+o(1))n$ labels. Thus
\[
 \liminf P_\sigma\ge\frac{l-b\,a(h)-10^{-7}}{h(K-b/w)}
\]
for positive numerator. The gain comes from needing the matching estimate at $q$ to pay only for $P$, since the larger costs have a separate bound.

The rational verifier \texttt{check\_centers371.py} uses the same subintervals and cover rows as Theorem~\ref{thm:concentration370}. It minimizes the displayed lower requirement on $K$ over $P=j/100$ for $24\le j\le50$ with $0.786P^2>h$. For each row it tries the earlier bisection rule and also the initial $b=\sigma+a(h)/2$ with $K$ increased to at least $b/F(b)$ when $F(b)>0$. Only feasible choices contribute. It uses $P_{0.06}\ge P_{0.12}$ and checks both bounds on every closed subinterval.

In the small range take $d=v/10$, $e=v/5$, $t=u=\lambda$ as before. For $\sigma=sv$, $s=0.04,0.06$, set $b=(s+0.003)v$. Then $a(\lambda)\le13\lambda/v$ and $b>\sigma+a(\lambda)/2$. Every $x\in X$ satisfies $p_x\ge\sigma$, since $c_x\le h_x n/2$. Thus the conditional estimate alone gives $m_x/n\ge Lp_x-o(1)$ outside $o(n)$ exceptions, where
\[
 L=0.786-\frac1{2500s^2}>0 .
\]
Indeed $\lambda/\sigma^2=v/(2500s^2)$. Since $b/w\ge10(s+0.003)$, the reserved cover bound yields
\[
 \liminf P_\sigma\ge
 \frac{1-13(s+0.003)}{1/L-10(s+0.003)}.
\]
Both denominators are positive and direct comparison proves the claims.
\end{proof}

These bounds concern nested sets of incidences. They do not preclude a graph with a large share of its missing edges at the same high-cost centers. The coefficient in Lemma~\ref{lem:conditional371} is below one even before the subtraction of $\mu/p_x$, so that estimate alone does not absorb every center's cost.

\section{Exact uniformly prime densities and enumeration}\label{nav:sec:actual-density}

The preceding interval extremal theorems concern a different graph for each starting integer. To attain their coefficients by uniformly prime graphs, one needs a single graph of each order that works for every interval. We now prove this transfer, including connectivity. The construction uses independent randomized group assignments in successive prime ranges; rather than demanding an exact prescribed divisibility pattern, it pads each observed pattern to a fixed cardinality. Consecutive pairs, not individual labels, are the units of the selection. This last feature allows the unused labels to be absorbed into a connected graph without a positive limiting loss in density.

\begin{lemma}[Quantitative multiscale padded pair patterns]\label{lem:multiscale-pair-patterns}
Let $s_N=\log\log N$, fix $0<a\le1$, and set
\[
 \epsilon=\exp(-a s_N^{1/3}),
 \qquad
 M=\left\lceil\exp\bigl(C_1\log^2(2/\epsilon)\bigr)\right\rceil,
\]
where $C_1$ is a sufficiently large absolute constant independent of $a$. The threshold for $N$ may depend on $a$. Set
\[
 Z_j=M^{2^j}\quad(j\ge0),\qquad
 j_0=\left\lfloor\frac{s_N}{2\log 2}\right\rfloor,
 \qquad X_0=N\exp(-\sqrt{\log N}).
\]
For $j\ge1$ the $j$th band consists of the primes $Z_{j-1}<p\le Z_j$ with $p\le X_0$. Let $J$ be the least integer with $Z_J\ge N$ and put
\[
 b_j=\begin{cases}
 \lceil100\log(2j/\epsilon)\rceil,&j\le j_0,\\
 \lceil1000j^2/\epsilon\rceil,&j>j_0,
 \end{cases}
 \qquad g_j=\lceil100j^2 b_j^2/\epsilon\rceil,
 \qquad T_j=\binom{g_j}{b_j},
 \qquad U_j=\prod_{i=1}^j T_i,\quad U=U_J.
\]
Partition an even-length subinterval of an interval of order $N$ into $n\ge N/4$ consecutive pairs, each containing one odd and one even label. Write $Q=\prod_{3\le p\le M}p$. Given an integer $H\le\exp(s_N/8)$, let $A_1,\ldots,A_h$ be disjoint periodic classes of pair indices, given by residue sets modulo $Q$, with $h\le H$ and densities $\alpha_i\ge\epsilon/H$.

Call a pair bad if it contains more than $b_j$ distinct prime divisors from some band $j$, or if a prime in $(X_0,N)$ divides either member. Remove every bad pair, its two immediate neighbors when present, and the first and last pairs. For all sufficiently large $N$, there exist an assignment of the primes of every band to groups in $[g_j]$ and padded patterns of size $b_j$ for the remaining pairs, each pattern containing the groups of all prime divisors from its band, such that each $A_i$ contains at least
\[
 (1-\epsilon)\alpha_i n/U
\]
remaining pairs with every prescribed tuple of padded patterns. Furthermore $U=N^{o(1)}$ and the proportion $D_N$ of ordered pairs of tuples disjoint in every coordinate satisfies $D_N\ge1-\epsilon$. All assertions are uniform in the interval start.
\end{lemma}
\begin{proof}
We first bound the number of removed pairs. The prime number theorem gives
\[
 \log M=O(s_N^{2/3}),\qquad
 \log Q=O(M)=\exp(O(s_N^{2/3}))=o(\sqrt{\log N}),
 \qquad J=O(s_N).
\]
In a fixed residue class of indices modulo $Q$, let $m$ be its number of pairs; $m=n/Q+O(1)=N^{1-o(1)}$ uniformly in the class. The odd member of a pair is an arithmetic progression of common difference $2Q$ on this residue class, and its even partner differs from it by $1$ or $-1$ with a fixed sign. A prime $p>M$ divides at least one of those members in at most $2m/p+2$ pairs. More generally, for a set of $k$ distinct primes greater than $M$, the condition that each divides at least one member of the pair prescribes at most $2^k$ residues modulo their product. This gives at most
\[
 2^k\left(m/\prod_{p\,\text{in the set}}p+1\right)
\]
pairs, by the Chinese remainder theorem. Mertens' estimate gives $\sum_{Z_{j-1}<p\le Z_j}p^{-1}\le2$ for every $j$ once $M$ is sufficiently large.

For $j\le j_0$ use the preceding count with $k=b_j$. Every pair containing more than $b_j$ distinct band primes is counted at least once by choosing a $b_j$-subset. Summing over subsets, its number in the given residue class is at most
\[
 m\frac{4^{b_j}}{b_j!}+(2Z_j)^{b_j}.
\]
The factorial inequality $b!\ge(b/e)^b$ and the choice of $b_j$ give $4^{b_j}/b_j!\le\epsilon/(1000j^2)$ for all sufficiently large $N$, uniformly in $j$. Indeed $b_j\ge8e$ and $(4e/b_j)^{b_j}\le 2^{-b_j}\le\epsilon/(1000j^2)$. The additive errors obey
\[
 \max_{j\le j_0}\log\bigl((2Z_j)^{b_j}\bigr)
 =O\bigl(\sqrt{\log N}\,s_N\bigr)=o(\log N).
\]
Thus their total over these bands is $N^{o(1)}=o(\epsilon m)$, uniformly in the residue class.

For $j>j_0$ use the first-moment bound instead. The number of offending pairs for these bands together is at most
\[
 4m\sum_{j>j_0}\frac1{b_j}
 +\frac{2\pi(X_0)}{\min_{j>j_0} b_j}
 \le \frac{\epsilon m}{125}
       + o(\epsilon m).
\]
Here we use $\sum_{j\ge1}j^{-2}<2$ and $X_0/m\ll Q\exp(-\sqrt{\log N})=o(1)$. If there are no such bands the second term is taken as zero. Combining the two estimates, the number of pairs exceeding a band threshold is at most $(\epsilon/50)m$ in each residue class for sufficiently large $N$. In a fixed residue class of size $m$, deleted neighbors can come only from bad pairs in the two adjacent residue classes, each of size at most $m+1$. Thus the number removed there at this stage, including the bad pairs themselves and the two boundary pairs, is at most $(\epsilon/50)(3m+2)+2\le (\epsilon/10)m$ for sufficiently large $N$, uniformly in the residue class.

The extra removal caused by primes in $(X_0,N)$ is controlled globally, rather than residue class by residue class. Counting multiples in the whole interval gives at most
\[
 \sum_{X_0<p<N}(N/p+1)
 =O(N/\sqrt{\log N})
\]
labels incident with such a prime. This uses $\log X_0=\log N-\sqrt{\log N}$, Mertens' estimate $\sum_{p\le x}1/p=\log\log x+B_1+O(1/\log x)$, and $\pi(N)=O(N/\log N)$. Removing pairs incident with these primes and their neighbors changes only the constant in this estimate. By complete-period counting over its $\alpha_i Q$ allowed residue classes, each $A_i$ has size $|A_i|=\alpha_i n+O(\alpha_i Q)=\alpha_i n(1+O(Q/n))\ge(\epsilon/2H)n$ for large $N$. Since $H\le\exp(s_N/8)$,
\[
 \frac{N/\sqrt{\log N}}{|A_i|}
 \ll H\epsilon^{-1}\exp(-s_N/2)=o(\epsilon).
\]
The total initial removal therefore loses at most an $\epsilon/5$ fraction of each $A_i$ for sufficiently large $N$.

Next we establish a simultaneous supply of padded patterns. Since $\binom gb\le(eg/b)^b$, with absolute constants we have
\[
 \log U_j\ll
 \begin{cases}
 j\log^2(2j/\epsilon),&j\le j_0,\\
 \epsilon^{-1}j^3\log(2j/\epsilon),&j>j_0.
 \end{cases}
\]
In particular $\log U=O(\epsilon^{-1}J^3\log(2J/\epsilon))=o(\log N)$, giving $U=N^{o(1)}$.

Choose the band assignments successively. For band $j$, assign each of its primes an independent uniform group in $[g_j]$. Independently for each remaining pair, use a random uniform permutation of the group names to pad its observed group set to size $b_j$. Every resulting pattern is marginally uniform on the $T_j$ possible $b_j$-subsets by symmetry, even if several prime divisors of the pair were assigned to the same group. This remains the marginal law conditional on the preceding band assignments.

Put $\theta_j=\epsilon/(100j^2)$. Set $U_0=1$. Inductively suppose that in each $A_i$ all prefix counts obtained through band $j-1$ are at least the size of its remaining set times $\prod_{t<j}(1-\theta_t)/U_{j-1}$. For a particular prefix class $C$ and a specified new pattern, let $Y$ be the number of members receiving that pattern. Its expectation equals $|C|/T_j\gg |A_i|/U_j$ since the initial removal and preceding relative losses total less than $\epsilon$. A change in the group assignment of prime $p$ can affect at most $2|A_i|/p+2Q$ pairs of $C$, by summing the progression bound over the residues of $A_i$. A change of an individual padding permutation affects at most one pair. The sum of squared bounded-difference constants is at most
\[
 C_3\bigl(|A_i|^2/Z_{j-1}+Q^2N\bigr)
\]
with an absolute $C_3$, using $\sum_{p>Z}p^{-2}\ll 1/Z$. Since $|A_i|\gg \epsilon N/H$ and $Q=N^{o(1)}$, we have $Q^2N/|A_i|^2\le N^{-1/2}$ for large $N$. The bounded-differences inequality~\cite{McDiarmid1989}, conditionally on earlier assignments, bounds the lower-tail probability by $\exp(-2\theta_j^2(\mathbb E Y)^2/\sum_i c_i^2)$, where $c_i$ are the change bounds of the independent group assignments and padding permutations. Inserting our estimates for the expectation and the squared change bounds gives
\[
 \Pr\bigl(Y<(1-\theta_j)|C|/T_j\bigr)
 \le\exp\bigl(-c\theta_j^2 U_j^{-2}
                   \min\{Z_{j-1},N^{1/2}\}\bigr)
\]
for an absolute constant $c>0$ (using $(u+v)^{-1}\ge\tfrac12\min\{u^{-1},v^{-1}\}$ for positive $u,v$).

There are at most $H U_j$ prefix-pattern conditions in this stage. We show that their total failure probability is strictly less than one. For $j\le j_0$, $\log Z_{j-1}\le \sqrt{\log N}\log M=o(\log N)$, so the minimum is $Z_{j-1}$. Taking $C_1$ sufficiently large ensures
\[
 2\log U_j+2\log(1/\theta_j)+|\log c|
 \le \tfrac12\,2^{j-1}\log M
\]
throughout this range. To justify this uniformly, $2\log(1/\theta_j)+|\log c|=2\log(100j^2/\epsilon)+|\log c|=O(\log(2j/\epsilon))$, with absolute constants. Thus the entire left-hand side is $O(j\log^2(2j/\epsilon))$. Now use the absolute boundedness, for all $0<\epsilon<1/10$ and $j\ge1$, of
\[
 \frac{j\log^2(2j/\epsilon)}
 {2^{j-1}\log^2(2/\epsilon)}.
\]
The boundedness follows by writing $\log(2j/\epsilon)=\log(2/\epsilon)+\log j$ and comparing with $j(1+\log j)^2/2^{j-1}$. Choosing the absolute $C_1$ larger than the resulting constant gives the displayed inequality, so the exponent in the failure estimate is at least $Z_{j-1}^{1/2}$. This dominates $\log H+\log U_j+1$ uniformly: at the first band $M^{1/2}/s_N\to\infty$ since $\log(2/\epsilon)\sim a s_N^{1/3}$, and generally $\log U_j\le\frac14\log Z_{j-1}$.

For $j>j_0$, $\log Z_{j-1}\ge 2^{j_0}\log M\gg\sqrt{\log N}$, and $\log(N^{1/2})\gg\sqrt{\log N}$. On the other hand $\log U_j+\log(1/\theta_j)$ is at most $\exp(O(s_N^{1/3}))=o(\sqrt{\log N})$ by the estimate for $\log U_j$, since $J=O(s_N)$ and $\epsilon^{-1}=\exp(a s_N^{1/3})$. The exponent in the failure estimate therefore again exceeds $\log H+\log U_j+1$ for sufficiently large $N$, uniformly in this range.

It follows by a union bound that one can fix the assignments in each band meeting all the relative lower bounds at that stage. Inducting through all bands, using $\prod_j(1-\theta_j)\ge1-\sum_j\theta_j\ge1-\epsilon/50$ and the initial removal estimate, every specified full tuple is supplied by at least $(1-\epsilon)\alpha_i n/U$ pairs of $A_i$ for large $N$.

Finally, for two independently uniform patterns in coordinate $j$, the probability of intersection is at most their expected intersection size $b_j^2/g_j\le\epsilon/(100j^2)$. The union bound over coordinates gives $D_N\ge1-\epsilon$. The family of padded tuples and all numerical parameters are independent of the interval start, as required.
\end{proof}

\begin{lemma}[Absorption of unused consecutive pairs]\label{lem:density-pair-absorption}
Let $P_0=P_0(N)\ge7$ be an integer and put
\[
 D=\prod_{3\le p\le P_0}(1-2/p),\qquad \xi=D/10^4,\qquad Q_0=\prod_{3\le p\le P_0}p.
\]
Partition an even interval of order $N$ into an even-length main block followed by an adjacent even-length reservoir of length $L$, and pair consecutive labels within each block. Suppose that $Q_0+h(N)=o(LD)$ for some nonnegative bound $h(N)$. Call a label good if the sum of reciprocals of its prime divisors $P_0<p<N$ is at most $\xi$ and the number of those divisors is at most $h(N)$.

Let some whole pairs in the main block have been assigned to a connected labeled core, including at least one pair. Suppose the first and last pairs in the main block are unused, and the odd labels at both ends of every internal run of unused pairs and at the inner ends of the two boundary runs are good. Suppose also there is a specified core vertex labeled by a good label. If the number $B$ of unused main-block pairs is at most $LD/10^4$, the unused labels together with the reservoir can, for sufficiently large $N$, be assigned to a path corona of backbone order $B+L/2$, attached by a single edge from its first backbone vertex to that specified core vertex. Its final backbone label is the smallest odd label of the main block.
\end{lemma}
\begin{proof}
Let $q=L/2$ and write the reservoir's odd labels as $v_i=v_0+2i$, $0\le i<q$. Call an odd label rough here if it is divisible by no prime at most $P_0$. In any subinterval occupying a fixed positive proportion of the reservoir, the count of indices $i$ for which both $v_i,v_{i+1}$ are rough equals $D$ times the number of candidate indices, up to an error $O(Q_0)$, uniformly in the interval, by complete-period counting. At each odd prime there are exactly two excluded residues (and no exclusion beyond oddness at prime two). The single-rough density among odds is at least $D$. The counting error for single rough labels is also $O(Q_0)=o(LD)$; the estimates remain valid for the varying cutoff $P_0$.

For any good label $x$ in the main block, the number of reservoir labels sharing a prime $P_0<p<N$ with $x$ is at most $L\xi+h(N)$, by summing $L/p+1$ over these prime divisors. Since the two labels are distinct members of the same interval of length $N$, they cannot share a prime at least $N$; any rough reservoir label also rules out all common primes at most $P_0$. The second term is $o(LD)$ by hypothesis. Thus on demanding one or two coprimality conditions with good labels, the rough candidate counts in a fixed positive portion of the reservoir remain bounded below by a constant times $LD$. We use this with explicit margins below.

Choose a rough $z=v_i$ from the first eighth of the reservoir's odd indices, excluding index $0$, coprime to the specified core label and the odd label at the inner endpoint of the last main-block run. Choose a rough $v_t$ with $t$ in the last quarter of odd indices, coprime to the odd label at the inner endpoint of the first run. There are at least $LD/32$ rough candidates in each stated range for large $N$; at most $2L\xi+2h(N)$ are forbidden. The two choices are distinct. Start with the order of reservoir indices in Lemma~\ref{lem:flexible-endpoint}, from $0$ to $t$, using its explicit increasing prefix $0,1,\ldots,t-1$ (or the full increasing order when $t=q-1$). Omit the chosen index of $z$ in that prefix. As it lies strictly inside the prefix, only one new gap of size two in the indices is introduced. All resulting reservoir backbone differences are two or four, between odd labels; a common prime would divide their difference and hence be two, which is impossible.

For each internal main-block unused run with odd endpoints $x,y$, choose a distinct edge $v_i v_{i+1}$ in the increasing prefix, with $q/4\le i\le q/2-2$, such that both labels are rough and $\gcd(x,v_i)=\gcd(y,v_{i+1})=1$. The same periodic count gives at least $LD/32$ rough edges in this range for large $N$. The two bad coprimality conditions exclude at most $2L\xi+2h(N)$ indices. Make the choices greedily with disjoint endpoints: each previous choice excludes at most four indices. There are at most $B\le LD/10^4$ runs, and the chosen $z$ is outside this range, so at every step a valid edge remains. Replace each selected reservoir edge by the odd labels of its corresponding run, in order from $x$ to $y$, with the coprime joining edges. Odd labels within a run have successive differences two.

Form the full backbone in the following order: $z$; the last main run from its inner endpoint towards the reservoir; the reservoir path just constructed with its inserted internal runs; and the first main run from its inner endpoint towards the beginning of the main block. The last odd label of the last main run and $v_0$ differ by two, because the two even-length blocks are adjacent and the last pair of the main block is unused. The junction from $z$ to that run and from $v_t$ to the first run were chosen coprime. As some main pairs were used and both boundary pairs unused, the two boundary runs are distinct. All these junctions use each unused odd label exactly once, and the final label is the smallest odd of the main block. Give the leaf at each backbone vertex the even partner of its odd label. All pendant edges are consecutive, and the graph's first backbone vertex joins the specified core label coprimely by the choice of $z$. This is the fixed path corona of the stated order, independent of the number and lengths of the runs.
\end{proof}

\begin{theorem}[Quantitative extremal transfer]\label{thm:upg-density-transfer}
Let $X_r(N)$ and $Y_r(N)$ be the maximum edge counts of uniformly prime graphs of order $N$ that are $K_{r+1}$-free and $r$-colorable, respectively. Use a superscript $\rm conn$ when connectedness is required. There is an absolute $c>0$ such that, with
\[
 s_N=\log\log N,\qquad \rho_N=\exp(-c s_N^{1/3}),
\]
uniformly for all integers $r\ge2$,
\[
\begin{aligned}
 N^{-2}X_r(N)&=f_r+O(\rho_N),& N^{-2}X_r^{\rm conn}(N)&=f_r+O(\rho_N),\\
 N^{-2}Y_r(N)&=l_r+O(\rho_N),& N^{-2}Y_r^{\rm conn}(N)&=l_r+O(\rho_N).
\end{aligned}
\]
Here $f_r,l_r$ are as in Theorem~\ref{thm:arithmetic-turan-limit}. All error constants are absolute. In particular, for $2\le r\le\log\log N$ the normalized errors are $O((\log\log\log N)^4/\log\log N)$.
\end{theorem}
\begin{proof}
We first treat $2\le r\le\log N$, allowing $r\le 2\log N$ in the even-order construction. A uniformly prime graph embeds in each interval host. The absolute error in Theorem~\ref{thm:arithmetic-turan-limit}, divided by $N^2$, is $O(1/(\log N\log\log N)+r/N)$ and suffices for the upper bounds in this range.

\emph{Parameters.} Fix $C_1$ from Lemma~\ref{lem:multiscale-pair-patterns}. Take a sufficiently small absolute $a>0$ as specified below, put $c=a/2$, and set
\[
 \epsilon=e^{-a s_N^{1/3}},\qquad
 \lambda=\sqrt{\epsilon}=\rho_N,\qquad P_0=\lceil\lambda^{-2}\rceil,
 \qquad D=\prod_{3\le p\le P_0}(1-2/p),\qquad \xi=D/10^4 .
\]
All prime products here are over primes. By Mertens' product theorem, $D\asymp(\log P_0)^{-2}$ since the ratios $(1-2/p)/(1-1/p)^2=1-1/(p-1)^2$ have positive limiting product over odd primes. Thus
\[
 \epsilon=o(\lambda D),\qquad
 \beta_0:=24/(P_0\xi)=o(\lambda D),
\]
as $\lambda(\log P_0)^4\to0$.

Take $M$, the bands, and the pattern parameters in Lemma~\ref{lem:multiscale-pair-patterns}, with its sufficiently large absolute constant $C_1$. In particular $M>P_0$, and
\[
 \sum_{j=1}^J\frac{b_j}{Z_{j-1}}\le\frac{\sum_{j=1}^J b_j}{M}
 \le \xi/2
\]
for large $N$: $\sum b_j\le\exp(O(s_N^{1/3}))$, whereas $\log M\sim C_1 a^2s_N^{2/3}$ and $\xi^{-1}=O(s_N^{2/3})$. The number of relevant prime divisors of any pair with no bad band and no prime in $(X_0,N)$ is at most
\[
 h_0=\pi(M)+\sum_{j=1}^J b_j=N^{o(1)}.
\]

First suppose $N$ is even and $2\le r\le 2\log N$. Set $L=2\lfloor\lambda N/2\rfloor$, $N_0=N-L$ and $n=N_0/2$. The first $N_0$ labels form the main block and the rest its reservoir. Pair consecutive labels in each block. The type $s=(S_o,S_e)$ of a main pair records the two disjoint sets of odd primes at most $M$ dividing its odd and even labels. When defining the small-prime type of one individual label include prime two for the even member. The periodic mass of the pair type is
\[
 \nu_s=\prod_{p\in S_o\cup S_e}p^{-1}
        \prod_{3\le p\le M,\,p\notin S_o\cup S_e}(1-2/p).
\]
Indeed the odd member and the even member are consecutive and their residues modulo the different odd primes are independent over a full period $Q=\prod_{3\le p\le M}p$ of pair indices. This formula holds for both pairing orientations. The marginal small-prime type of a uniformly chosen member of a random pair has the law $\mu_{\rm pat}$ on the primes up to $M$: the odd-prime marginals in each of the two roles are the independent Bernoulli variables of parameters $1/p$, and the factor two distinguishes the roles.

Call a pair small-bad if either member's sum of reciprocals of prime divisors in $(P_0,M]$ exceeds $\xi/2$. In a full period its total mass is at most $4\xi^{-1}\sum_{p>P_0}p^{-2}$ by Markov's inequality and the union bound. Exclude all these pairs and their immediate neighbors, treating the rule periodically on the whole index line. The excluded mass is at most $12\xi^{-1}\sum_{p>P_0}p^{-2}\le\beta_0$.

\emph{Controlling the number of pair types.}
Put $X=\sum_{p\in S_o\cup S_e}\log p$. Under the full periodic law $\nu$, the events $p\in S_o\cup S_e$ are independent for distinct odd primes and have probabilities $2/p$. For $0\le u\le1$ we have $e^u-1\le(e-1)u$. Hence
\[
 \mathbb E_\nu e^{X/\log M}
 =\prod_{3\le p\le M}\left(1+\frac{2(p^{1/\log M}-1)}p\right)
 \le \exp\left(\frac{2(e-1)}{\log M}
       \sum_{3\le p\le M}\frac{\log p}{p}\right)\ll1
\]
by partial summation and the prime number theorem. This estimate precedes all exclusions. With $K=\lceil 2\log(1/\epsilon)\log M\rceil$, the mass of types with $X>K$ is $O(\epsilon^2)\le\epsilon$ by Markov's inequality. Discard those types. Each of the remaining pair types is determined by the two squarefree products $\prod_{p\in S_o}p$ and $\prod_{p\in S_e}p$, both at most $e^K$. Consequently there are at most $H=\lceil e^{2K}\rceil$ types of this kind. Let $A_s$ be the set of indices in each such type surviving the small-bad exclusion, and write $\alpha_s$ for its periodic density. Both the pair-type condition and the periodic exclusion of bad pairs and their neighbors depend only on the index modulo $Q$; consequently each $A_s$ is a union of residue classes modulo $Q$, as required by Lemma~\ref{lem:multiscale-pair-patterns}. Discard classes with $\alpha_s<\epsilon/H$, another loss at most $\epsilon$ in periodic mass; from now on take $\alpha_s=0$ for all discarded classes. We have
\[
 0\le\alpha_s\le\nu_s,\qquad
 \sum_s\alpha_s\ge1-\beta,\qquad\beta:=\beta_0+2\epsilon.
\]
The retained densities are independent of the initial integer and of the pairing orientation: replacing the odd label $x$ by $-x$ modulo $Q$ changes the partner $x+\sigma$ to $-x-\sigma$, reverses the order of neighboring pairs, and preserves the divisibility conditions, including the logarithmic cutoff. Hence all the periodic masses and exclusions that define these classes are unchanged.

In particular
\[
 \log H\le 2K+1=(4C_1a^3+o(1))s_N.
\]
Fix $a\in(0,1]$ so small that $4C_1a^3<1/8$. This is possible because $C_1$ is independent of $a$. Then $H\le\exp(s_N/8)$ for all sufficiently large $N$, and the retained classes meet the hypotheses of Lemma~\ref{lem:multiscale-pair-patterns}.

We will use the lemma to exclude bad pairs for the larger primes, their neighbors, and the two boundary pairs. In particular no label selected for the core, or in a pair adjacent to a selected pair, can be in a small-bad pair, a pair exceeding a band threshold, or a pair incident with a prime in $(X_0,N)$. Consequently all such labels are good in the sense of Lemma~\ref{lem:density-pair-absorption}: the reciprocal mass from $(P_0,M]$ is at most $\xi/2$, from $(M,X_0]$ at most $\sum_j b_j/Z_{j-1}\le\xi/2$, and there are at most $h_0$ relevant prime divisors in total. The hypotheses on the absorption parameters are valid here, since $Q_0=\prod_{3\le p\le P_0}p\le Q=N^{o(1)}$, $h_0=N^{o(1)}$, $L\sim\lambda N$, and $LD=N^{1-o(1)}$.

We next specify the abstract graph, independently of the interval start. Let $\bar\mu_{\rm pat}$ be the small-prime marginal obtained by selecting a member of a pair with equal probabilities for the two roles, now under the subprobability law $\alpha$. For each type $S$, $\bar\mu_{\rm pat}(S)\le\mu_{\rm pat}(S)$, and the sum of these reduced masses is at least $1-\beta$.

The pair type $s=(\varnothing,\varnothing)$ has a substantial surviving mass. It is enough to avoid divisibility of its two labels by every odd prime $p\le P_0$, and divisibility of all six labels comprising the pair and its neighbors by every $P_0<p\le M$. Its surviving mass before the class-density cutoff is therefore at least
\[
 D\prod_{P_0<p\le M}(1-6/p)\gg(\log M)^{-6}.
\]
All factors in the displayed product are positive because $P_0\ge7$; the estimate follows by comparing the factors with $(1-1/p)^6$ and applying Mertens' theorem. This pair type passes the logarithmic cutoff and also the density cutoff $\epsilon/H$, since $H\ge M$ and $(\log M)^{-6}\gg\epsilon/M$. In particular, the masses of the empty individual type and of the even type containing only prime two are both at least a constant times $(\log M)^{-6}$.

Take the finite quotient optimization defining $F_r(M)$ (respectively $L_r(M)$) before Lemma~\ref{lem:interval-finite-turan}, replacing the original type masses by $\bar\mu_{\rm pat}$. Let $Q_*$ denote an optimizing graph after removal of zero-mass vertices and let $w_v$ denote its weights. Its weighted objective $F'$ satisfies
\[
 F'\ge F_r(M)-\beta
 \qquad\text{(respectively }F'\ge L_r(M)-\beta\text{)}.
\]
Indeed, in an original optimizer replace each nonempty mass by its reduced mass and reduce the empty weights proportionally; the total mass lost is at most $\beta$. The change of the weighted edge sum is at most the total mass lost, as in Lemma~\ref{lem:interval-finite-turan}, since the sums of weights are at most one. This reduced graph is still admissible. The empty mass is split over at most $r$ vertices.

Split each retained pair type $s$ into subtypes $t$ by choosing its two endpoints' quotient vertices. For a nonempty individual type its quotient vertex is unique. If the odd endpoint has empty type, divide its pair mass among the zero-type vertices in the proportions $w_v/\bar\mu_{\rm pat}(\varnothing)$. These subtypes have masses $\gamma_t$, summing to $\alpha_s$ for every underlying pair type, and their marginal is $w_v$. Explicitly, if $c_{t,v}$ is the number of endpoints of subtype $t$ with quotient vertex $v$, then
\[
 w_v=\tfrac12\sum_t\gamma_t c_{t,v}.
\]
There are at most $Hr$ subtypes.

Let $\mathcal T=\prod_{j=1}^J\binom{[g_j]}{b_j}$ be the family of padded tuples. For each tuple and each subtype $t$, create
\[
 m_t=\left\lfloor(1-3\epsilon)\gamma_t n/U\right\rfloor
\]
designated pairs of vertices with the corresponding quotient endpoints and the given tuple. Let $k=U\sum_t m_t$ be the number of designated pairs. These pairs are labeling units, and their internal edges need not be present. Write $n_v=\sum_t m_t c_{t,v}$ for the number of vertices of quotient type $v$ per tuple, and $\widetilde w_v=Un_v/N_0$ for its weight relative to the main block. Rounding gives
\[
 0\le\widetilde w_v\le(1-3\epsilon)w_v,\qquad
 \sum_v\bigl((1-3\epsilon)w_v-\widetilde w_v\bigr)
 \le HrU/n=N^{-1+o(1)}.
\]
Here $H\le\exp(s_N/8)$, $r\le2\log N$, $U=N^{o(1)}$ and $n\asymp N$. All the bounds are uniform in $r$. Remove all vertices of the quotient whose rounded weight vanishes. The remaining quotient includes an empty-type vertex and an even-only type vertex by the explicit lower bound for these two masses and the negligible total rounding loss. If this quotient is disconnected, join its components by edges from one empty-type vertex to one chosen vertex of each other component. All such edges are small-prime compatible and form bridges between the components. No clique of size at least three is created, and in the colorable case one may permute colors independently in each of the other components so that its new joining edge is properly colored. Thus the resulting quotient $Q_*'$ is connected and remains admissible under the desired restriction.

Between any two core vertices put an edge exactly when their quotient vertices are adjacent in $Q_*'$ and their padded tuples are disjoint coordinatewise. The graph is a subgraph of a blow-up of $Q_*'$, and so inherits the clique or coloring restriction. Every remaining quotient vertex has at least one core slot of every possible tuple. Because $g_j\ge3b_j$, for any two tuples there is a third tuple disjoint from both in every coordinate. It follows that two distinct vertices of a single quotient class have a common neighbor in any adjacent quotient class. Each quotient class has such an adjacent class because the quotient is connected and has at least two vertices. Thus all vertices of any one quotient class lie in the same connected component of the core. For each quotient edge there is also at least one core edge between its classes, by choosing disjoint tuples; connectedness of the quotient then forces the core to have just one component.

For an arbitrary main block, apply Lemma~\ref{lem:multiscale-pair-patterns} to the retained periodic classes. For every underlying type $s$ and tuple, the total demand over its subtypes is at most $(1-3\epsilon)\alpha_s n/U$, whereas the supply is at least $(1-\epsilon)\alpha_s n/U$. We may thus assign distinct pairs of actual labels to all designated pairs of the fixed graph. Each core edge receives relatively prime endpoints: a common prime at most $M$ is ruled out by the quotient compatibility, one in $(M,X_0]$ by the disjoint group patterns, and one in $(X_0,N)$ by the eligibility condition. A prime at least $N$ cannot divide two distinct labels in an interval of order $N$.

There are $B=n-k$ unused main pairs, with
\[
 B\le (\beta+3\epsilon)n+HrU.
\]
By the numerical choices $\beta=\beta_0+2\epsilon$, $\beta_0+\epsilon=o(\lambda D)$ and $HrU=N^{o(1)}$, this is at most $LD/10^4$ for sufficiently large $N$. The first and last main pairs are unused and each endpoint pair adjacent to a selected pair is good. All core labels are good as well. Choose any one core vertex as a fixed attachment vertex. Lemma~\ref{lem:density-pair-absorption} then assigns the unused main pairs and the reservoir to a path corona of backbone order $B+L/2$ joined to that vertex by a bridge. Thus there is one fixed connected uniformly prime graph of order $2k+2B+L=N$, independent of the interval. Attaching a tree by a bridge preserves $K_{r+1}$-freeness and $r$-colorability for $r\ge2$.

The number of ordered disjoint tuple pairs is $D_N U^2$, and therefore the core edge count is
\[
 D_N U^2\sum_{vw\in E(Q_*')}n_v n_w
 =D_N N_0^2\sum_{vw\in E(Q_*')}\widetilde w_v\widetilde w_w .
\]
Removal of zero rounded weights loses nothing from the rounded sum, and adding the quotient bridges can only increase it. The total rounding loss estimate, the weight-product bound, and $D_N\ge1-\epsilon$ now give
\[
 \begin{split}
 \frac{e(G)}{N^2}
 &\ge(1-\epsilon)(1-L/N)^2
       \bigl((1-3\epsilon)^2(F_r(M)-\beta)
                    -HrU/n\bigr)\\
 &\ge f_r-O(\lambda),
 \end{split}
\]
using $F_r(M)\ge f_r$ and the fact that all coefficients lie in $[0,1/2]$. The identical estimate, with $L_r$ and $l_r$ in place of $F_r$ and $f_r$, holds in the colorable case. The implied constant is absolute, uniformly for $2\le r\le 2\log N$ in the even-order construction.

For odd $N$, use the fixed even-order graph constructed for $N-1$ and for the given $r$, labeling it on the final $N-1$ integers of the interval. Add one new leaf at the last backbone vertex of the padding corona, whose label is the smallest odd label of that even interval. The difference to the remaining first label is one, or is two with both labels odd, so the new edge also has coprime labels. This graph is fixed, and the restrictions are preserved. For $2\le r\le\log N$ we have $r\le 2\log(N-1)$ for large $N$ and $\rho_{N-1}\sim\rho_N$. The change in normalization costs $O(1/N)$.

\emph{Larger restrictions.} Put $R=\lfloor\log N\rfloor$. A uniformly random $R$-coloring keeps a fraction $1-1/R$ of the host edges in expectation. Passing to the interval limits for each integer $R$ gives
\[
 (1-1/R)3/\pi^2\le l_R\le f_R\le 3/\pi^2.
\]
Both coefficient sequences are nondecreasing. For $r>R$ every one of the four graph maxima lies between $Y_R^{\rm conn}(N)$ and the host edge count. The latter is $(3/\pi^2+O(1/(\log N\log\log N)))N^2$ by Theorem~\ref{thm:interval-triangle-free-extremum}. Since $1/R=o(\rho_N)$, the results already proved at $R$ give the asserted errors for all larger $r$ as well.
\end{proof}

\begin{corollary}[Quantitative extremal UPG densities]\label{cor:actual-upg-density}
With $\rho_N$ as in Theorem~\ref{thm:upg-density-transfer},
\[
 \operatorname{ex}_{\rm UP}(N)
 =\frac{3N^2}{\pi^2}+O(\rho_N N^2),\qquad
 \operatorname{ex}_{\rm UP}^{\rm conn}(N)
 =\frac{3N^2}{\pi^2}+O(\rho_N N^2).
\]
For the bipartite and triangle-free classes the corresponding coefficient is $2/\pi^2$, and for the $K_4$-free and three-colorable classes it is $83/(32\pi^2)$, in every case with the same error order and with or without connectivity.
\end{corollary}
\begin{proof}
The host edge estimate of Theorem~\ref{thm:interval-triangle-free-extremum} gives the unrestricted upper bound. For the lower bound take $r=\lfloor\log N\rfloor$ in Theorem~\ref{thm:upg-density-transfer}. Theorem~\ref{thm:arithmetic-turan-large-r} gives $3/\pi^2-f_r=O(1/(r(\log r)^2))=o(\rho_N)$. Thus a connected uniformly prime graph with the stated lower edge bound exists for every sufficiently large order $N$. Take $r=2,3$ and use Theorems~\ref{thm:interval-triangle-free-extremum} and~\ref{thm:interval-k4-exact} to obtain the remaining assertions.
\end{proof}

The rate $\rho_N$ tends to zero and in particular satisfies $\rho_N=o((\log\log N)^{-d})$ for every fixed exponent $d>0$. We do not assert that it is optimal.

\begin{theorem}[Sharp triangle supersaturation just above the arithmetic threshold]\label{thm:upg-sharp-triangle-supersaturation}
Let $\eta=\eta_N>0$ tend to zero and put
\[
 a_N=\frac{1}{\log N\log\log N},\qquad L_\eta=\log\log(1/\eta),\qquad
 m_N=\left\lceil(2/\pi^2+\eta)N^2\right\rceil .
\]
If $a_N=o(\eta)$, uniformly in the starting integer of an order-$N$ interval $I$,
\[
 \boxed{\displaystyle
 \min_{\substack{G\subseteq H_I\\ e(G)\ge m_N}} \#K_3(G)
 =(e^{-\gamma}+o(1))\frac{\eta N^3}{L_\eta}.}
\]
Here the minimum is over spanning subgraphs, and $\#K_3$ counts unordered triangles. If, in addition, $\rho_N=o(\eta)$ with $\rho_N$ from Theorem~\ref{thm:upg-density-transfer}, the same asymptotic holds over all uniformly prime graphs of order $N$ with at least $m_N$ edges, and over connected such graphs. The upper bounds can be achieved with exactly $m_N$ edges in all these assertions.
\end{theorem}
\begin{proof}
Write $J=6/\pi^2$. For the lower bound take the three-slot coupling of Lemma~\ref{lem:primewise-clique-coupling} with $z=(\log N)/2$ and select vertices independently uniformly inside their specified types. The resulting law on ordered vertex triples will be denoted by $Q$. Let $P_z=\prod_{p\le z}p=N^{1/2+o(1)}$ and $J_z=\prod_{p\le z}(1-p^{-2})$. The uniform relative type counting estimate in Theorem~\ref{thm:interval-triangle-free-extremum} yields, for each distinct compatible ordered pair, its probability in two specified slots:
\[
 \frac{1+O(P_z/N)}{J_zN^2}.
\]
Let $X$ count the number of graph edges between the three selected slots; repetitions of a vertex cannot give three edges. Every spanning subgraph with $e(G)\ge m_N$ therefore satisfies
\[
 \mathbb E_Q X-2\ge
 \frac{6\eta}{J}-O(a_N+P_z/N)
 =\left(\frac{6}{J}+o(1)\right)\eta .
\]
Here we used $J_z-J=O(a_N)$ and the hypothesis $a_N=o(\eta)$. Since $X\le2+\mathbf1_{\{X=3\}}$, the probability of $X=3$ is at least this last bound.

The density of $Q$ relative to three independent uniform interval vertices is the type likelihood $R_z$ of Lemma~\ref{lem:triangle-likelihood-tail}, multiplied by $1+O(P_z/N)$, uniformly on its support. Indeed conditional selection has denominator $n_{S_1}n_{S_2}n_{S_3}$, and $n_S=N\mu_{\rm pat}(S)(1+O(P_z/N))$ for every type. The types under $Q$ have exactly the law of the lemma. Apply it with $h=\eta$ and discard a set of $Q$-mass $O(\eta^2)=o(\eta)$. The remaining density is at most $(e^\gamma/J+o(1))L_\eta$. Under independent uniform vertices the event $X=3$ has probability $6\#K_3(G)/N^3$. We obtain
\[
 \left(\frac{6}{J}+o(1)\right)\eta
 \le\left(\frac{e^\gamma}{J}+o(1)\right)L_\eta
             \frac{6\#K_3(G)}{N^3}+o(\eta),
\]
which proves the lower bound, also for uniformly prime graphs by a labeling in the interval.

For the matching upper bound let $y=\tfrac12\log(1/\eta)$, so $y\to\infty$ and $\log y\sim L_\eta$. The assumption on $\eta$ implies $y=O(\log\log N)$ and $y<z$ for large $N$. Put
\[
 A=\{u\in I:u\text{ odd and }p\mid u\text{ for all odd }p\le y\},
 \quad B=\{u\in I:p\nmid u\text{ for all }p\le y\}.
\]
They are disjoint odd classes for sufficiently large $N$. Their prime-pattern masses are $\alpha_y=\prod_{p\le y}p^{-1}$ and $v_y=\prod_{p\le y}(1-1/p)$ respectively. By the relative type estimate at cutoff $z$, the number of edges between them in the truncated host is
\[
 (1+O(P_z/N))N^2\alpha_y v_y\prod_{y<p\le z}(1-p^{-2}).
\]
All pairs of prescribed small-prime patterns are compatible, and the last product is the compatibility probability on the remaining independent coordinates. The deletion of large-prime conflicts costs $O(a_NN^2)$. By the prime number theorem and Mertens' theorem, $\alpha_y v_y=\exp(-y+o(y))=\eta^{1/2+o(1)}\gg\eta$, and the tail product tends to one. Thus the actual interval contains $\gg\eta N^2$ available edges between $A,B$ (indeed their number divided by $\eta N^2$ tends to infinity).

Start with the parity cut of $H_I$ and add exactly $m_N-e(\text{parity cut})=(1+o(1))\eta N^2$ of these odd--odd edges. The parity cut has $JN^2/3+O(a_NN^2)$ edges. Every triangle now has one even vertex and its unique odd--odd edge between $A,B$, because the added graph on the odd vertices is bipartite. Any even common neighbor of such a pair avoids every odd prime at most $y$, so its number of possible choices is at most
\[
 Nv_y+O\!\left(\prod_{p\le y}p\right)
 =(e^{-\gamma}+o(1))\frac{N}{L_\eta}.
\]
We used complete-period counting and $y=O(\log\log N)$, making the error $N^{o(1)}$. This proves the stated upper bound and exact edge count.

For the connected uniformly prime upper bound, take a connected uniformly prime graph $H$ of order $N$ with $e(H)=JN^2/2+O(\rho_NN^2)$ by Corollary~\ref{cor:actual-upg-density}. Label it in $I=[1,N]$. Only $O(\rho_NN^2)$ edges of the interval host are absent in $H$. Start with the parity-cut edges in $H$ together with any spanning tree $T$ of $H$. This uses $JN^2/3+O(\rho_NN^2+N)$ edges, so exactly $(1+o(1))\eta N^2$ more edges are needed. As $\rho_N=o(\eta)$, the available edges of $H$ between $A,B$, excluding those already used by $T$, still suffice. Retain just the chosen edges, the parity cut of $H$, and $T$. The graph is connected, is uniformly prime by spanning-subgraph closure, and has exactly $m_N$ edges. Those triangles not using an edge of $T$ are bounded by the same common-neighbor estimate. The at most $(N-1)(N-2)$ triangles using a tree edge contribute $O(N^2)=o(\eta N^3/L_\eta)$ under the stated hypotheses. This supplies the matching upper bound also without the connectivity requirement.
\end{proof}

\begin{corollary}[Exact quadratic enumeration rates]\label{cor:upg-enumeration-exact}
Let $U(N)$ and $U^{\rm conn}(N)$ denote the numbers of labeled uniformly prime graphs on a fixed $N$-element vertex set, with the latter restricted to connected graphs. Then
\[
 \lim_{N\to\infty}N^{-2}\log_2 U(N)
 =\lim_{N\to\infty}N^{-2}\log_2 U^{\rm conn}(N)=3/\pi^2.
\]
More precisely, both normalized logarithms are $3/\pi^2+O(\rho_N)$. The analogous two normalized logarithms restricted to $r$-colorable graphs are both $l_r+O(\rho_N)$ uniformly for $r\ge2$. In particular the connected bipartite count has normalized logarithm $2/\pi^2+O(\rho_N)$.
\end{corollary}
\begin{proof}
Every uniformly prime graph is realized, after some permutation of vertices, as a spanning subgraph of the coprimality graph on $[1,N]$. Consequently $U(N)\le N!2^{e(H_{[1,N]})}$. For $2\le r\le\log N$ the $r$-colorable restriction has at most $r^N$ color assignments in that host; every realization uses only cut edges, so the bound becomes
$N!r^N2^{M_r(H_{[1,N]})}$. The factorial and color factors have logarithms $O(N\log N)$ uniformly in the indicated range of $r$. The quantitative host estimates in the proof of Theorem~\ref{thm:upg-density-transfer} thus give the claimed upper estimates. For larger $r$, the unrestricted upper bound suffices since $0\le 3/\pi^2-l_r\le 3/(\pi^2r)=o(\rho_N)$ uniformly in this range. For the lower rates use the connected extremal sequences of Corollary~\ref{cor:actual-upg-density} and Theorem~\ref{thm:upg-density-transfer}; in any one such labeled host keep a fixed spanning tree and independently retain or delete every other edge. The resulting $2^{e(G)-N+1}$ graphs are all connected and uniformly prime by the spanning-subgraph principle, with the same colorability restriction if imposed. The quantitative edge lower bounds and the loss of only $N-1$ tree edges give the asserted lower estimates.
\end{proof}

\begin{corollary}[Growing clique restrictions for uniformly prime graphs]\label{cor:upg-growing-clique}
Let $r=r_N\to\infty$ be an integer sequence such that
\[
 r(\log r)^2\rho_N\longrightarrow0.
\]
Then the differences between the unrestricted uniformly prime extremal edge count and the extremal counts subject to either $K_{r+1}$-freeness or $r$-colorability are both asymptotic to
\[
 \frac{e^{-2\gamma}N^2}{2r(\log r)^2}.
\]
The same statement holds when each extremum is taken over connected uniformly prime graphs. In particular the hypothesis holds whenever $r\to\infty$ and $r\le\log\log N$, since $s_N(\log s_N)^2\exp(-c s_N^{1/3})\to0$.
If instead $r(\log r)^3\rho_N\to0$, each of these differences is $N^2 A_r+o(N^2 A_r/\log r)$, with $A_r$ as in Theorem~\ref{cor:sequential-cut-large-r}. This strengthened hypothesis also holds throughout the stated range $r\le\log\log N$.
\end{corollary}
\begin{proof}
Subtract the estimates of Theorem~\ref{thm:upg-density-transfer} from those of Corollary~\ref{cor:actual-upg-density}. After dividing by $N^2$, the two differences are $3/\pi^2-f_r$ and $3/\pi^2-l_r$, each up to $O(\rho_N)$. By hypothesis this error is $o(1/(r(\log r)^2))$. Theorem~\ref{thm:arithmetic-turan-large-r} now gives the first result. Under the strengthened hypothesis $O(\rho_N)=o(A_r/\log r)$, so Theorem~\ref{cor:sequential-cut-large-r} gives the second expansion.
\end{proof}

\section{Growing clique restrictions beyond the complete-period range}
\label{sec:rough497}

We return to the interval hosts. The simultaneous estimates of Theorems~\ref{thm:arithmetic-turan-large-r} and~\ref{cor:sequential-cut-large-r} can be extended without counting complete periods through the clique parameter. We first compare the two optimization problems directly, then evaluate their common loss in two regimes.

Write $R(z)$ for the labels in $I$ divisible by no prime at most $z$, $T(z)=|R(z)|$, $L=\log r$ and $S=N/L$. Define
\[
 D_{\rm f}=e(H_I)-\operatorname{ex}(H_I,K_{r+1}),\qquad
 D_{\rm c}=e(H_I)-M_r(H_I).
\]
Throughout this section $r=r_N\to\infty$ is integral and $\delta>0$ is fixed. For general intervals all unconditional estimates are uniform in the starting point. In Theorem~\ref{thm:local497}, uniformity over a family of intervals requires uniform comparison constants in $T(r)\asymp S$ and a uniform local error for each fixed prime window.

\begin{theorem}[Two scales of comparison on arbitrary intervals]\label{thm:compare497}
For $r\le N^{1-\delta}$, either loss $D$ satisfies
\[
 D=\frac{T(r)^2}{2r}+O_\delta\left(\frac{N^2}{rL^3}\right).
\]
For $r\le N^{1/2-\delta}$ one has the sharper comparison
\[
 0\le D_{\rm c}-D_{\rm f}
 \ll_\delta \frac{N^2}{rL^{7/2}}.
\]
\end{theorem}
\begin{proof}
We record the sieve bounds used below. For $r/L\le y\le rL$, $T(y)\ll_\delta S$. For an integer $d$ coprime to all primes up to $y$ with $d\le N^{1-\eta}$, $\eta>0$ fixed, the number of multiples of $d$ in $R(y)$ is $\ll_\eta S/d$. Indeed the quotients form an interval of length $M=N/d+O(1)$. Apply Lemma~\ref{lem:level-dependent-sieve} at $\min(y,M^{1/(2s_0)})$, whose logarithm is $\gg_\eta L$, and use Mertens' estimate. The first assertion follows with $d=1$.

Within $R(y)$ the number of distinct unordered pairs sharing a prime above $z$, for $y\le z\le rL$, is
\begin{equation}\label{eq:tail497}
 \ll_\delta S^2/(zL).
\end{equation}
For primes through $N^{1-\delta/2}$ sum the squared sieve bounds using $\sum_{p>z}p^{-2}\ll1/(z\log z)$. Larger common primes are less than $N$ by the difference bound. Their total contribution is $O(N^{1+\delta/2})$ by summing $(N/p+1)^2$ even over integers, since $N^{1+\delta/2}zL/S^2\le N^{-\delta/2}L^4=o(1)$.

On $R(r)$ ordinary Tur\'an and~\eqref{eq:tail497} force loss at least $T(r)^2/(2r)-O_\delta(S^2/(rL)+S)$. Conversely dedicate $\pi(r)$ colors to the classes of least prime divisor at most $r$ and color $R(r)$ independently and uniformly with the remaining colors. The expected loss is at most $T(r)^2/(2(r-\pi(r)))$. This proves the first assertion since $S=o(S^2/(rL))$.

Now assume $r\le N^{1/2-\delta}$. For $r/L\le y\le r\le z\le rL$, form the complete multipartite graph $J$ on $R(y)$ with one class per least prime divisor in $(y,z]$ and all remaining vertices singleton. The actual induced host lies inside $J$. An extra edge either shares a prime above $z$, or shares $p\in(y,z]$ and has an endpoint divisible by another prime $q\in(y,p)$. As $pq\le N^{1-\delta}$ eventually, the sieve bound gives
\begin{align*}
 e(J)-e(H_I[R(y)])
 &\ll_\delta \frac{S^2}{zL}
 +S^2\sum_{y<p\le z}\frac1{p^2}\sum_{y<q<p}\frac1q\\
 &\ll_\delta \frac{S^2}{zL}+\frac{S^2}{yL^2}.
\end{align*}
Both sums are over primes. On $2^j y<p\le\min(2^{j+1}y,z)$ the inner sum is $O((j+1)/L)$, since each dyadic interval above $y$ contributes $O(1/L)$ by $\pi(x)\ll x/\log x$ and $\log y\asymp L$. On this same interval the sum of $p^{-2}$ is $O(1/(2^j yL))$. Thus the double sum is
\[
 \ll \frac1{yL^2}\sum_{j\ge0}\frac{j+1}{2^j}\ll\frac1{yL^2}.
\]

By Lemma~\ref{lem:arithmetic-heavy-classes}, $\operatorname{ex}(J,K_{r+1})=M_r(J)$. Write $s=\pi(y)$. Merge $s$ disjoint random pairs of colors of an optimal $r$-cut of $J$, padding by empty parts if necessary. Each crossing edge is lost with probability $s/\binom r2$, since $2s\le r$ eventually. Restrict the merged cut to the actual host and give each of the $s$ earlier prime classes its own fresh color. This keeps every host edge outside the induced graph. Comparing with the upper bound $M_r(J)$ inside $R(y)$ gives
\[
 D_{\rm c}-D_{\rm f}\le e(J)-e(H_I[R(y)])+O_\delta(S^2s/r^2).
\]
Take $y=r/\sqrt L$ and $z=r\sqrt L$. Since $s\ll y/L$, each of the tail, overlap and merging terms is $O_\delta(S^2/(rL^{3/2}))$. This gives the second assertion.
\end{proof}

The next statement identifies the role of the local frequency of prime divisors around $r$. Even a second-order estimate for $T(r)$ itself is unnecessary if we retain that count in the normalization.

\begin{theorem}[Second-order loss from local prime frequencies]\label{thm:local497}
Assume $r\le N^{1/2-\delta}$ and $T=T(r)\asymp S$. Suppose that for some fixed $\kappa>0$ and every fixed $0<a<b$, uniformly for primes $ar<p\le br$,
\[
 |\{x\in R(ar):p\mid x\}|=(\kappa+o(1))T/p.
\]
For either loss,
\[
 D=\frac{T^2}{2r}\left(1-\frac{2\kappa\log\kappa}{L}+o(1/L)\right).
\]
\end{theorem}
\begin{proof}
For any such fixed window the count of labels in $R(ar)$ divisible by $p$ and another prime of the window is
$\ll (S/p)\sum_{ar<q\le br}1/q=O_{a,b,\delta}(S/(pL))$, using distinct primes in the sieve estimate above. Thus the least-prime classes have the same asymptotic sizes. Summing these classes between $r$ and $tr$ in either direction gives, for fixed $t>0$,
\[
 T(tr)/T=1-\kappa\log t/L+o(1/L)
\]
by partial summation of the prime number theorem.

Fix $0<a<\min(1,\kappa)$ and $b>\max(1,\kappa)$. In the multipartite graph of the preceding proof with $y=ar,z=br$, let $c_p$ be the least-prime class sizes. The pairs missing from the complete graph on $R(ar)$ number at most
\[
 \tfrac12\sum_{ar<p\le br}c_p^2+O_\delta(S^2/(brL))+o_{a,b,\delta}(S^2/(rL)).
\]
Here the tail constant is independent of $a,b$ because $r/L\le ar\le r\le br\le rL$ eventually for each fixed choice. The overlap term is $O_\delta(S^2/(arL^2))$. Lemma~\ref{lem:arithmetic-heavy-classes} therefore gives
\[
 2D_{\rm f}\ge \frac{T(ar)^2}{r}
 +\sum_{ar<p\le br}\big((c_p-T(ar)/r)_+^2-c_p^2\big)
 -O_\delta(S^2/(brL))-o_{a,b,\delta}(S^2/(rL)),
\]
where the diagonal term $T(ar)$ from twice the complete graph edge count is absorbed since $T(ar)\asymp T$ and $rL/T\ll rL^2/N=o(1)$. The prime number theorem converts the sum multiplied by $rL/T^2$ to the integral
\[
 \int_a^b\big((\kappa/t-1)_+^2-\kappa^2/t^2\big)\,dt
 =-a+2\kappa\log(a/\kappa)+\kappa^2/b.
\]
Indeed the integrands from $rc_p/T$ converge uniformly on the prime mesh and $(L/r)\sum_{ar<p\le br}\delta_{p/r}$ converges weakly to Lebesgue measure there. Thus the lower limit of $L(2rD_{\rm f}/T^2-1)$ is at least $-2\kappa\log\kappa-a-O(1/b)$. The lower limit in $N$ is taken with $a,b$ fixed. We may now send $b$ to infinity and then $a$ to zero.

For the other direction take fixed $b>t>\kappa$. Dedicate $\pi(tr)$ colors to the earlier classes. Among the remaining $k=r-\pi(tr)$ parts assign each least-prime class for $tr<p\le br$ to a different part. There are $O_b(r/L)$ such classes and their sizes are at most $(\kappa/t+o(1))T/r$, strictly below $\lfloor T(tr)/k\rfloor$ eventually. Fill these and the other parts to balanced sizes. The independent classes save their internal pairs, so
\[
 2D_{\rm c}\le T(tr)^2/k-\sum_{tr<p\le br}c_p^2+O(T+r).
\]
Here $c_p$ again counts labels with least prime divisor $p$. Since $T/r\to\infty$ and $t>\kappa$, rounding down the smallest part does not affect feasibility. Rounding the balanced sizes adds at most $k$ to the sum of squares, and the linear terms from pair counts cost $O(T)$. Thus $O(T+r)=o(T^2/(rL))$. Using $r/k=1+t/L+o(1/L)$, the upper limit of $L(2rD_{\rm c}/T^2-1)$ is at most
\[
 t-2\kappa\log t-\kappa^2(1/t-1/b).
\]
After the upper limit in $N$ with fixed $t,b$, let $b\to\infty$ and then $t\downarrow\kappa$. Since $D_{\rm f}\le D_{\rm c}$ the two limits agree.
\end{proof}

\begin{corollary}[Subpolynomial clique sizes]\label{cor:subpoly497}
If $\log r=o(\log N)$, then uniformly over intervals, for either loss,
\[
 D=\frac{T(r)^2}{2r}\big(1+o(1/L)\big)
 \sim\frac{e^{-2\gamma}N^2}{2rL^2}.
\]
If also $L\log L=o(\log N)$, then $D=N^2A_r(1+o(1/L))$ with $A_r$ as in Theorem~\ref{cor:sequential-cut-large-r}.
\end{corollary}
\begin{proof}
Apply Lemma~\ref{lem:level-dependent-sieve} to $I$ at cutoff $r$ and to the intervals of quotients by $p$ at cutoff $ar$ for $ar<p\le br$. Their lengths are $N$ and $N/p+O(1)$ respectively. The sieve parameters tend to infinity uniformly. Mertens' product estimate gives $T(r)\sim e^{-\gamma}N/L$ and $\kappa=1$ in Theorem~\ref{thm:local497}. Under the stronger assumption the sieve parameters divided by $\log L$ tend to infinity. Hence the relative sieve error is $o(1/L)$ and the product estimate in Theorem~\ref{cor:sequential-cut-large-r} finishes the proof.
\end{proof}

\begin{corollary}[A polynomial range with a sign change]\label{cor:poly497}
On $[1,N]$ let $r=\lfloor N^\alpha\rfloor$ with fixed $1/3<\alpha<1/2$. Put
\[
 C_\alpha=1+\log((1-\alpha)/\alpha),\qquad
 \kappa_\alpha=\frac1{(1-\alpha)C_\alpha}.
\]
Write $X=\log N$, $L=\log r$, and put
\[
 B_\alpha=2\alpha(1-\kappa_\alpha)-2\kappa_\alpha\log\kappa_\alpha.
\]
Then
\[
 T(r)=\frac{C_\alpha N}{X}
 \left(1+\frac{1-\kappa_\alpha}{X}+o(1/X)\right).
\]
For either loss the exact rough count and the explicit leading term give, respectively,
\begin{align*}
 D&=\frac{T(r)^2}{2r}
 \left(1-\frac{2\kappa_\alpha\log\kappa_\alpha}{L}+o(1/L)\right),\\
 D&=\frac{C_\alpha^2N^2}{2rX^2}
 \left(1+\frac{B_\alpha}{L}+o(1/L)\right).
\end{align*}
Both correction coefficients are positive below the unique root $\alpha_*$ of $(1-\alpha)C_\alpha=1$ in this range and negative above it.
\end{corollary}
\begin{proof}
Since $r^3>N$ eventually, the survivors are $1$, primes above $r$, and products of two primes above $r$, including squares. Put $m=\pi(\sqrt N)$ and $h=\pi(r)$. Counting each product by its smaller prime gives
\[
 T(r)=1+\pi(N)-h+\sum_{r<p\le\sqrt N}\pi(N/p)
 -\frac{m(m-1)-h(h-1)}{2}.
\]
The last fraction is $(2+o(1))N/X^2$ since $\alpha<1/2$. By the prime number theorem with remainder used in Theorem~\ref{cor:sequential-cut-large-r}, partial summation gives
$\pi(x)=\operatorname{li}(x)+O(x/\log^3 x)
=x/\log x+x/\log^2 x+O(x/\log^3 x)$.
Consequently
\[
 \sum_{r<p\le\sqrt N}\pi(N/p)
 =\frac{N}{X}\int_\alpha^{1/2}\frac{du}{u(1-u)}
 +\frac{N}{X^2}\int_\alpha^{1/2}\frac{du}{u(1-u)^2}
 +O_\alpha(N/X^3).
\]
Indeed the summed remainders are $O_\alpha(N/X^3)$ since $\sum_{r<p\le\sqrt N}1/p=O_\alpha(1)$. For the two main terms replace $d\pi(t)$ by $dt/\log t$. The discrepancy in the counting function is $O_\alpha(t/X^3)$ and the derivatives of the summands are $O(N/(Xt^2))$, giving the same error by partial summation including endpoints. Substitute $u=\log t/X$ and use $\log r=\alpha X+O(N^{-\alpha})$.

The first integral is $C_\alpha-1$. The second equals $C_\alpha-1+2-1/(1-\alpha)$ by adding the primitive $1/(1-u)$ to that of the first. Including $\pi(N)$ and the subtracted fraction gives the second coefficient $C_\alpha-1/(1-\alpha)=C_\alpha(1-\kappa_\alpha)$ for $T(r)$.

For fixed $0<a<b$ and $ar<p\le br$, the quotient of a multiple of $p$ in $R(ar)$ by $p$ is either one or a prime above $ar$, since $(ar)^3>N$ eventually. There are $1+\pi(N/p)-\pi(ar)$ choices, asymptotic uniformly to $N/(p(1-\alpha)X)$ because $\alpha<1/2$. Thus Theorem~\ref{thm:local497} applies with $\kappa=\kappa_\alpha$ and any fixed $0<\delta<1/2-\alpha$. This gives the first loss formula. Squaring the rough-count expansion and using $L/X\to\alpha$ gives the second.

The derivative of $(1-\alpha)C_\alpha-1$ is $-C_\alpha-1/\alpha<0$. The endpoint limits are $(2\log 2-1)/3$ and $-1/2$. Both summands of $B_\alpha$ have the sign of $1-\kappa_\alpha$. Hence both normalizations give the same transition. At the root the signs of the smaller remainders are undetermined.
\end{proof}

\paragraph{Verification.}
With $z=1-2\alpha$, the logarithm in $C_\alpha$ is
$2\sum_{j\ge0}z^{2j+1}/(2j+1)$. After the first $24$ terms the positive tail is at most $2z^{49}/(49(1-z^2))$. Rational evaluation at the endpoints certifies
\[
 0.361896256634889<\alpha_*<0.361896256634890.
\]
The scripts in \texttt{anc/rough498} check these signs and the integral identities. They also check $16$ prime and semiprime cases, $300$ interval comparisons, $2500$ matching parameters and $77$ small multipartite cases by the procedures in \texttt{V498\_README.txt}. The finite tests supplement the asymptotic proofs.

These results concern the interval hosts. They do not by themselves give a transfer error of the same order for uniformly prime graphs or resolve the fixed five-clique problem.

\chapter{Extremal theory with template constraints}\label{nav:chap:template-extremal}

The fixed-budget edge bounds and their exact leading coefficients come first, followed by density-dependent lower bounds and the exact maximum-complexity scale in Theorem~\ref{thm:template-double-log-density}. The later sections separate algebraic upper bounds from the tree and bounded-degree constructions, and conclude with the exact two-template extremal number.

\section{Sharp extremal orders for bounded template complexity}\label{nav:sec:fixed-template}
\label{sec:template-extremal}
\begin{definition}[Extremal functions with a template budget]\label{def:template-extremal}
For $k\ge1$, define $E_k(N)$ as the maximum number of edges in a uniformly prime graph of order $N$ with template complexity at most $k$. Let $E_k^{\rm conn}(N)$ denote the corresponding maximum restricted to connected graphs.
\end{definition}

Corollary~\ref{cor:template-smooth-edge} supplies upper bounds, and the following construction achieves their orders of magnitude even under connectivity.

\begin{theorem}[Fixed-template extremal theorem]\label{thm:fixed-template-extremal}
For every fixed $k\ge1$, as $N\to\infty$,
\[
 E_k^{\rm conn}(N)\asymp_k E_k(N)\asymp_k N(\log N)^{k-1}.
\]
For $k\ge2$, the connected graphs attaining the stated lower-bound order have template complexity exactly $k$ for all sufficiently large $N$. In particular, every positive integer occurs as the template complexity of connected uniformly prime graphs of all sufficiently large orders.
\end{theorem}
\begin{proof}
The upper bound is Corollary~\ref{cor:template-smooth-edge}; for $k=1$ the path supplies the matching lower bound. Fix $k\ge2$ and write $q=k-1$. Choose $q$ distinct odd primes $p_1,\ldots,p_q$ in an interval $[X,3X/2]$ with $X\ge5$. Such a choice is possible by the prime number theorem for any fixed $q$. Set
\[
 B=\prod_{j=1}^q p_j,\qquad K=B-1.
\]
For each $i\in\{1,\ldots,q\}$ choose a positive exponent $e_i$ sufficiently large that $H_i=p_i^{e_i}>K$ and
\[
 e_i\equiv1\pmod{p_j-1}\quad (j\ne i).
\]
These conditions are simultaneously satisfied by taking an exponent one more than a sufficiently large multiple of the least common multiple of the indicated moduli; when $q=1$ there is no congruence condition. Fix a power $L$ of $B$ with $L>\max_i H_i$. All these parameters depend only on $k$.

Let $n=\lfloor N/L\rfloor$ and $d_0=N-nL$. For sufficiently large $N$, $n\ge2$. Start with $n$ disjoint paths of order $L$, assigning positions $0,\ldots,L-1$ along each path and calling its position-$K$ vertex the root. Join the roots of paths indexed $a,b\in\{0,\ldots,n-1\}$ whenever $|a-b|$ is positive and all its prime factors belong to $S=\{p_1,\ldots,p_q\}$. In particular, consecutive roots are joined, so the resulting graph is connected. Attach a path of length $d_0$ at the last vertex (position $L-1$) of the last path, using $d_0$ additional vertices. This fixes a graph $G_N$ of order $N$, independent of the starting integer.

We construct $q+1=k$ templates. In template zero give the successive positions of path $a$ the offsets $aL,aL+1,\ldots,aL+L-1$. In template $i$ for $1\le i\le q$, reverse the first $H_i$ offsets of every path block, retaining the remaining offsets in increasing order. Thus the root offsets within a block are
\[
 r_0=K=B-1,\qquad r_i=H_i-1-K=H_i-B\quad(1\le i\le q).
\]
All path edges have difference one except, in template $i$, the joining edge between the reversed prefix and the remaining suffix, whose offsets within its block are $0$ and $H_i$. Its difference is $H_i=p_i^{e_i}$, and both endpoints are congruent to $r_i$ modulo $p_i$. The last position of each path retains its offset $aL+L-1$ in every template, so the $d_0$ extra vertices can always receive the final $d_0$ offsets consecutively along their path. Each root edge has difference $L|a-b|$, and its endpoint offsets are congruent to $r_i$ modulo each prime of $S$ in template $i$ (including template zero). Therefore the only possible prime obstructions for template $i$ are divisibility of the starting label plus $r_i$ by primes of $S$.

For any $p_j\in S$, the residues $r_0,r_1,\ldots,r_q$ modulo $p_j$ are pairwise distinct. Indeed, $r_0\equiv-1$, $r_j\equiv0$, and for $i\ne j$ Fermat's little theorem gives $r_i\equiv p_i^{e_i}\equiv p_i\pmod{p_j}$. The latter residues are nonzero, pairwise distinct because differences of the chosen primes have absolute value less than $p_j$, and none equals $-1$: a smaller odd prime cannot equal $p_j-1$, and a larger one in $[X,3X/2]$ differs from $p_j$ by less than $p_j-1$. Consequently, a given prime $p_j$ can invalidate at most one of the $q+1$ templates for any starting integer. Since there are only $q$ such primes, at least one template is valid. Hence $G_N$ is uniformly prime and $\tau(G_N)\le k$.

For the edge count, the paths and the padding contribute $N-n$ edges, and the root graph contributes exactly
\[
 \sum_{\substack{1\le d<n\\p\mid d\Rightarrow p\in S}}(n-d).
\]
To bound this sum below, put $p_{\max}=\max S$ and let $M=\lfloor \log(n/2)/(q\log p_{\max})\rfloor$. All $(M+1)^q$ products $\prod_{i=1}^q p_i^{b_i}$ with $0\le b_i\le M$ are distinct and at most $n/2$. Each contributes at least $n/2$ to the sum. As $n\asymp_k N$, this gives $|E(G_N)|\gg_k N(\log N)^{k-1}$. Finally, if $\tau(G_N)\le k-1$ for arbitrarily large $N$, Corollary~\ref{cor:template-smooth-edge} would imply $|E(G_N)|=O_k(N(\log N)^{k-2})$ along those orders, contradicting the lower bound. This proves the exact-template assertion.
\end{proof}

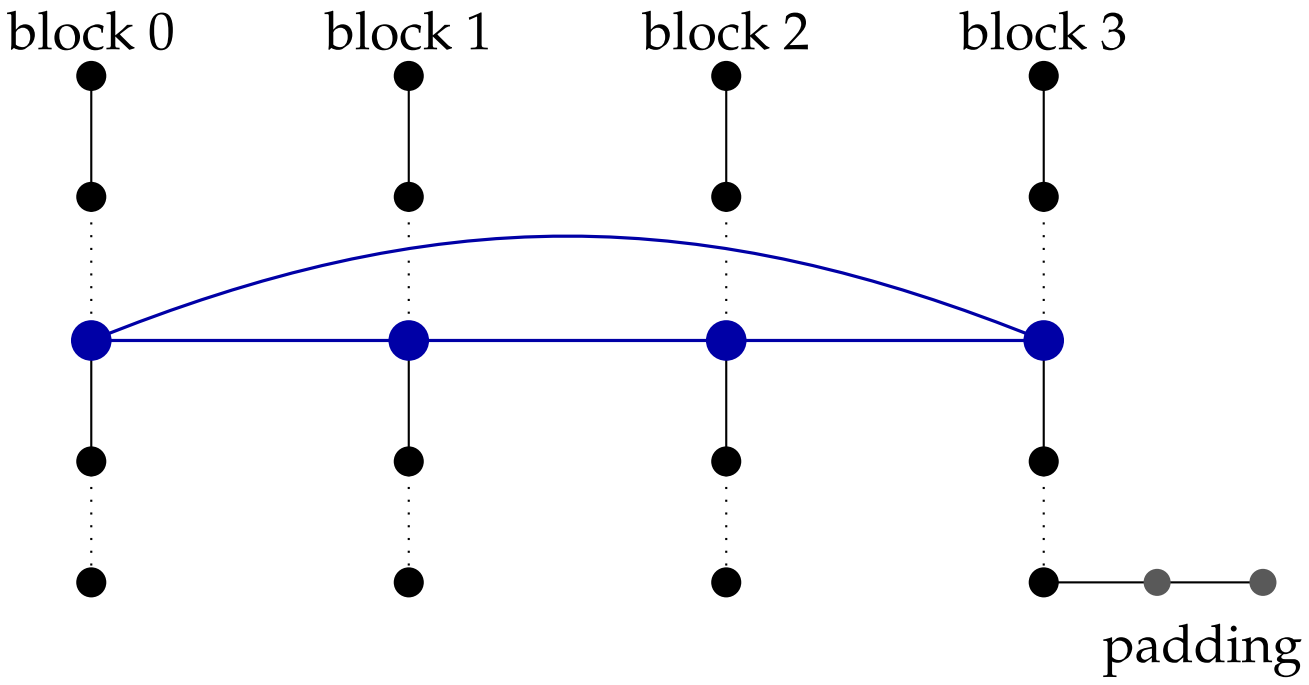
\begin{figure}[!htbp]
\centering
\begin{tikzpicture}[x=1cm,y=1cm,font=\small,dot/.style={circle,fill=black,inner sep=2pt},core/.style={circle,fill=blue!65!black,inner sep=2.7pt},leaf/.style={circle,fill=black!65,inner sep=1.8pt},term/.style={circle,fill=teal!70!black,inner sep=2.8pt},num/.style={circle,draw,fill=white,inner sep=1.5pt,minimum size=5.5mm},numblue/.style={num,draw=blue!70!black,fill=blue!9},numred/.style={num,draw=red!65!black,fill=red!8},boxnode/.style={rectangle,rounded corners=2pt,draw,fill=white,inner sep=3pt},blue/.style={blue!65!black,semithick},light/.style={black!60},red/.style={red!65!black,semithick}]
\coordinate (a0) at (0.000,1.850);
\coordinate (b0) at (0.000,1.050);
\coordinate (r0) at (0.000,0.100);
\coordinate (c0) at (0.000,-0.700);
\coordinate (e0) at (0.000,-1.500);
\coordinate (a1) at (2.100,1.850);
\coordinate (b1) at (2.100,1.050);
\coordinate (r1) at (2.100,0.100);
\coordinate (c1) at (2.100,-0.700);
\coordinate (e1) at (2.100,-1.500);
\coordinate (a2) at (4.200,1.850);
\coordinate (b2) at (4.200,1.050);
\coordinate (r2) at (4.200,0.100);
\coordinate (c2) at (4.200,-0.700);
\coordinate (e2) at (4.200,-1.500);
\coordinate (a3) at (6.300,1.850);
\coordinate (b3) at (6.300,1.050);
\coordinate (r3) at (6.300,0.100);
\coordinate (c3) at (6.300,-0.700);
\coordinate (e3) at (6.300,-1.500);
\coordinate (p1) at (7.050,-1.500);
\coordinate (p2) at (7.750,-1.500);
\draw (a0)--(b0);
\draw[dotted] (b0)--(r0);
\draw (r0)--(c0);
\draw[dotted] (c0)--(e0);
\draw (a1)--(b1);
\draw[dotted] (b1)--(r1);
\draw (r1)--(c1);
\draw[dotted] (c1)--(e1);
\draw (a2)--(b2);
\draw[dotted] (b2)--(r2);
\draw (r2)--(c2);
\draw[dotted] (c2)--(e2);
\draw (a3)--(b3);
\draw[dotted] (b3)--(r3);
\draw (r3)--(c3);
\draw[dotted] (c3)--(e3);
\draw[blue] (r0)--(r1);
\draw[blue] (r0) to[bend left=22] (r3);
\draw[blue] (r1)--(r2);
\draw[blue] (r2)--(r3);
\draw (e3)--(p1);
\draw (p1)--(p2);
\node[dot] at (a0) {};
\node[dot] at (b0) {};
\node[core] at (r0) {};
\node[dot] at (c0) {};
\node[dot] at (e0) {};
\node[dot] at (a1) {};
\node[dot] at (b1) {};
\node[core] at (r1) {};
\node[dot] at (c1) {};
\node[dot] at (e1) {};
\node[dot] at (a2) {};
\node[dot] at (b2) {};
\node[core] at (r2) {};
\node[dot] at (c2) {};
\node[dot] at (e2) {};
\node[dot] at (a3) {};
\node[dot] at (b3) {};
\node[core] at (r3) {};
\node[dot] at (c3) {};
\node[dot] at (e3) {};
\node[leaf] at (p1) {};
\node[leaf] at (p2) {};
\node at (0.000,2.150) {block 0};
\node at (2.100,2.150) {block 1};
\node at (4.200,2.150) {block 2};
\node at (6.300,2.150) {block 3};
\node at (7.350,-1.950) {padding};
\end{tikzpicture}
\caption[Fixed-template rooted path blocks]{Schematic fixed-template host for the prime set $S=\{3,5\}$: four vertical path blocks of order $L$, each with blue root at position $K$. Smooth-distance edges join roots at index differences one or three. Dotted segments suppress path vertices; the padding path is attached to the final vertex of the last block.}
\label{fig:fixed-template-path-blocks}
\end{figure}

\begin{example}[Three templates]\label{ex:three-templates}
For $k=3$ a smaller explicit choice than that in the general proof is $S=\{3,5\}$, $B=15$, $K=14$, $H_1=27$, $H_2=25$ and $L=225$. The three block permutations are the increasing order, the reversal of the first $27$ offsets, and the reversal of the first $25$ offsets. Their root offsets are $14,12,10$, which are pairwise distinct modulo both $3$ and $5$, as required. This gives connected uniformly prime graphs of order $N$ and size $\Omega(N(\log N)^2)$ with exactly three templates for sufficiently large $N$.
\end{example}

\subsection{Exact leading coefficients for fixed template budgets}

The order estimate in Theorem~\ref{thm:fixed-template-extremal} can be sharpened to an exact leading coefficient. The optimization involves only finitely many primes and integer residue-set sizes.

\begin{theorem}[Exact fixed-template leading coefficient]\label{thm:template-leading-constant}
Fix $k\ge2$ and put $s=k-1$. Define
\[
 \lambda_k=\frac{1}{s!}
 \max\frac{\min_{1\le i\le k}\prod_{j=1}^{s} f_{j,i}}
 {\prod_{j=1}^{s}p_j\log p_j},
\]
where the maximum ranges over distinct primes $k\le p_1<\cdots<p_s$ and positive integers $f_{j,i}$ satisfying $\sum_{i=1}^k f_{j,i}\le p_j$ for every $j$. This maximum is positive, attained, and reducible to a finite search depending only on $k$. As $N\to\infty$ with $k$ fixed,
\[
 E_k(N)=\lambda_k N(\log N)^{k-1}
          +O_k\bigl(N(\log N)^{k-2}\bigr).
\]
In particular, $\lambda_2=1/(2\log 2)$.
\end{theorem}

\begin{proof}
For a fixed set $S$ of $s$ primes let $A_S(x)$ count positive integers at most $x$ whose prime factors all belong to $S$, including one. Counting nonnegative integer exponent vectors in the simplex $\sum_{p\in S}e_p\log p\le\log x$ gives
\[
 A_S(x)=\frac{(\log x)^s}{s!\prod_{p\in S}\log p}
        +O_S((1+\log x)^{s-1}).
\]
Indeed, the union of the unit cubes based at the admissible exponent vectors contains this simplex and is contained in the simplex with the right-hand side increased by $\sum_{p\in S}\log p$. Integrating the counting estimate yields
\begin{equation}\label{eq:template-weighted-smooth}
 \sum_{\substack{1\le d<X\\p\mid d\Rightarrow p\in S}}(X-d)
 =\frac{X(\log X)^s}{s!\prod_{p\in S}\log p}
   +O_S\bigl(X(1+\log X)^{s-1}\bigr).
\end{equation}
Here and below a condition $p\mid d\Rightarrow p\in S$ quantifies over primes $p$. Restricting the sum to $d$ divisible by $B=\prod_{p\in S}p$ changes it by at most $O_S(X(1+\log X)^{s-1})$, since the excluded exponent vectors have a zero coordinate. For arbitrary prime sets, including sets depending on $N$, the elementary bound
\begin{equation}\label{eq:template-uniform-smooth}
 A_S(N)\le\prod_{p\in S}\left(1+\frac{\log N}{\log p}\right)
\end{equation}
holds by bounding the coordinates individually.

\emph{Residue disjointness and the edge upper bound.}
Take a minimum cover of a graph with $\tau(G)\le k$. Its global prime support has size at most $k-1$ by Theorem~\ref{thm:template-support}. If the cover has fewer than $k$ members, the support has fewer than $s$ primes, or some template uses fewer than $s$ primes, then \eqref{eq:template-uniform-smooth}, applied to that template, gives $|E(G)|=O_k(N(1+\log N)^{s-1})$. Indeed, for any given positive difference there are at most $N$ unordered offset pairs. Otherwise the cover has exactly $k$ members $t_1,\ldots,t_k$, and every member uses all $s$ supporting primes $p_1,\ldots,p_s$.

For each $p_j$, the sets $R_{p_j}(t_i)$ of Definition~\ref{def:prime-support} are nonempty and pairwise disjoint. If a residue at $p_j$ made two templates invalid, the remaining $k-2$ templates could be made invalid independently using the other $k-2$ primes, one for each template. The Chinese remainder theorem would then contradict the covering property. Thus $p_j\ge k$, and $f_{j,i}=|R_{p_j}(t_i)|$ satisfies the constraints in the theorem. Put $F_i=\prod_j f_{j,i}$.

For the moment fix the support. Edges whose difference is not divisible by $B$ contribute $O_S(N(1+\log N)^{s-1})$. For each supported difference $d$ divisible by $B$, the smaller offset in template $t_i$ must lie in one of $F_i$ residue classes modulo $B$, by the Chinese remainder theorem. The number of possible pairs of difference $d$ is at most
\[
 \frac{F_i}{B}(N-d)+O(B).
\]
Summation by \eqref{eq:template-weighted-smooth}, with the error $O(B A_S(N))$ absorbed, gives for every $i$
\[
 |E(G)|\le
 \frac{F_i}{B\,s!\prod_{p\in S}\log p}N(\log N)^s
 +O_S(N(1+\log N)^{s-1}).
\]
Minimizing over $i$ yields the desired coefficient for this support.

\emph{Matching construction.}
Fix any admissible prime tuple and integer array. For each $j$ choose pairwise disjoint subsets of $\mathbb Z/p_j\mathbb Z$ of sizes $f_{j,1},\ldots,f_{j,k}$. Write $a=\min_i F_i$ and $m=\lfloor N/B\rfloor$. For each template index $i$ select $a$ distinct residues $r_{i,1},\ldots,r_{i,a}$ modulo $B$, represented in $[0,B-1]$, from the product of its selected residue sets. There are $F_i\ge a$ such residues by the Chinese remainder theorem.

Construct a graph with vertices $(b,l)$, $0\le b<m$, $1\le l\le a$, and $N-am$ further isolated vertices (note that $a\le B$). For each fixed $l$, join $(b,l)$ and $(b',l)$ if their positive index difference has all prime divisors in $S$. Template $i$ assigns offset $bB+r_{i,l}$ to $(b,l)$ and bijectively assigns the remaining offsets to the isolated vertices. All edge differences are supported on $S$, and at prime $p_j$ only the residues selected for template $i$ can obstruct it. Since each prime can obstruct at most one template and there are only $k-1$ primes, these templates cover every start. By \eqref{eq:template-weighted-smooth},
\[
 |E(G)|=a\sum_{\substack{1\le d<m\\p\mid d\Rightarrow p\in S}}(m-d)
 =\frac{a}{B\,s!\prod_{p\in S}\log p}N(\log N)^s
   +O_S(N(1+\log N)^{s-1}).
\]
For fixed parameters, replacing $m$ by $N/B$ in the leading term has the claimed error.

\emph{Finiteness and uniformity.}
The arithmetic--geometric mean inequality gives
\[
 \min_i F_i\le\left(\prod_{i=1}^k F_i\right)^{1/k}
              \le\prod_{j=1}^{s}\frac{p_j}{k}.
\]
Hence the candidate coefficient is at most $1/(s!k^s\prod_j\log p_j)$. The first $s$ primes at least $k$, with $f_{j,i}=\lfloor p_j/k\rfloor$, give a strictly positive candidate, say $L_k$. Any tuple with $\prod_j\log p_j>1/(s!k^s L_k)$ cannot improve it, so the maximum is attained over a finite set. The construction gives $E_k(N)\ge (L_k/2)N(\log N)^s$ for all sufficiently large $N$.

For an extremal graph all $s$ prime coordinates must occur in every template for sufficiently large $N$, by the lower-order bound above. If its prime support is $S$, \eqref{eq:template-uniform-smooth} implies
\[
 \frac{|E(G)|}{N(\log N)^s}
 \le\prod_{p\in S}\left(\frac1{\log N}+\frac1{\log p}\right).
\]
The factors are bounded above by a constant for large $N$. If even one prime exceeds a sufficiently large fixed cutoff depending on $k$ and $L_k$, the right-hand side is less than $L_k/2$ for all sufficiently large $N$. Thus all extremal supports are contained in a fixed finite set of primes, uniformly in $N$. The fixed-support upper estimate now has error $O_k(N(\log N)^{s-1})$. The construction at an optimizing tuple gives the matching lower estimate. Finally, for $k=2$ the upper coefficient bound is $1/(2\log p_1)$ and is attained at $p_1=2$ with both sizes one.
\end{proof}

\begin{corollary}[Exact three-template leading coefficient, including connected graphs]\label{cor:three-template-leading}
As $N\to\infty$,
\[
 E_3(N)=\frac{N(\log N)^2}{21\log 3\log 7}+O(N\log N),
 \qquad
 E_3^{\rm conn}(N)=\frac{N(\log N)^2}{21\log 3\log 7}+O(N\log N).
\]
The unique optimizing prime support in Theorem~\ref{thm:template-leading-constant} for $k=3$ is $\{3,7\}$.
\end{corollary}
\begin{proof}
If the smaller prime is at least five, the arithmetic--geometric mean bound in the theorem is at most $1/(18\log 5\log 7)$, less than $1/(21\log 3\log 7)$ because $5^6>3^7$. For smaller prime three, its three sizes are necessarily all one, and the best coefficient for the other prime $q$ is $\lfloor q/3\rfloor/(6q\log 3\log q)$. The value at $q=7$ exceeds that at $q=5$ because $5^{10}>7^7$. For $q\ge11$ the value is at most $1/(18\log 3\log 11)$, strictly smaller because $11^6>7^7$. This proves the first formula and uniqueness of the support.

For connectivity, take $m=\lfloor N/21\rfloor$ disjoint path blocks of order $21$, with positions $0,\ldots,20$. Join the vertices at position two across distinct blocks whose index difference is supported on $\{3,7\}$, and independently do the same at position five. The adjacent-block edges and the local paths make the graph connected for $m\ge1$. Attach the remaining $N-21m$ vertices consecutively as a path at position twenty of the last block.

Use three templates, assigning offsets within each block in increasing order, reversing the first nine offsets, or reversing the first seven offsets, respectively, and adding $21b$ in block $b$. The two distinguished positions have offsets
\[
 (2,5),\qquad(6,3),\qquad(4,1),
\]
respectively. The path edges have difference one except for the prefix-joining edge of difference nine in the second template and seven in the third. The padding retains consecutive offsets in all three templates. The interblock edges have differences $21d$ with $d$ supported on $\{3,7\}$. Consequently the forbidden residue sets are contained in the following pairwise disjoint sets within each prime coordinate:
\[
 \begin{array}{c|ccc}
 &t_1&t_2&t_3\\\hline
 3&\{2\}&\{0\}&\{1\}\\
 7&\{2,5\}&\{3,6\}&\{0,1,4\}
 \end{array}
\]
The extra residue zero in the last entry accounts for the joining edge of difference seven. Every start therefore admits one of the three templates. The number of edges is
\[
 N-m+2\sum_{\substack{1\le d<m\\p\mid d\Rightarrow p\in\{3,7\}}}(m-d).
\]
By \eqref{eq:template-weighted-smooth} this attains the stated leading coefficient, and the unrestricted bound supplies the upper estimate. The constructed graphs have template complexity exactly three for all sufficiently large $N$, since the two-template bound is $O(N\log N)$.
\end{proof}

\begin{corollary}[Decay of the fixed-budget coefficients]\label{cor:template-coefficient-large-k}
As $k\to\infty$, the coefficients of Theorem~\ref{thm:template-leading-constant} satisfy
\[
 \log\lambda_k=-2k\log k-k\log\log k+k+o(k).
\]
This concerns the coefficients for fixed budgets, not a uniform asymptotic for growing budgets as $N\to\infty$.
\end{corollary}
\begin{proof}
With $s=k-1$, the arithmetic--geometric mean bound gives
$\lambda_k\le (s!k^s(\log k)^s)^{-1}$. For a lower estimate take the first $s$ primes $p_j\ge k$ and use all sizes $\lfloor p_j/k\rfloor$. The prime number theorem gives $p_s=O(k\log k)$, hence
$\sum_j\log\log p_j=s\log\log k+o(k)$.
Writing $r_j=k\lfloor p_j/k\rfloor/p_j$, we have $1/2\le r_j\le1$. There are only $o(k)$ primes below $k\sqrt{\log k}$ by the prime number theorem, whereas for the other primes $r_j\ge1-1/\sqrt{\log k}$. It follows that $\sum_j\log r_j=o(k)$. The coefficient of this construction has logarithm
\[
 -\log(s!)-s\log k-\sum_j\log\log p_j+\sum_j\log r_j.
\]
Stirling's formula shows that this and the log of the upper bound have the asserted asymptotic.
\end{proof}

For fixed $k\ge4$, Theorem~\ref{thm:fixed-template-extremal} gives the order of growth under the connectivity restriction.

\subsection{Bipartite and nonbipartite extremal scales}

The full leading scale for a fixed number of templates is closely tied to bipartiteness. For $k\ge2$, let $E_k^{\rm bip}(N)$ and $E_k^{\triangle}(N)$ be the maxima defining $E_k(N)$ restricted to bipartite and triangle-free graphs, respectively. Write $E_k^{\rm nb}(N)$ for the corresponding maximum restricted to nonbipartite graphs; use an additional superscript $\rm conn$ for the connected variants.

The parity-separated support theorem (Theorem~\ref{thm:parity-separated-support}) applies whenever a graph has no balanced proper two-coloring, meaning one with class sizes differing by at most one. It splits each minimum template cover into two independent parity covers, with at most $t-1$ odd supporting primes in an inclusion-minimal parity cover of $t$ templates. We use this principle here for the fixed-budget edge extrema. Its proof appears later in this chapter and uses the prime-support argument of Theorem~\ref{thm:template-support}.

For an integer $h\ge1$, define
\[
 \gamma_h=\frac{1}{2h!\log 2}
 \max\frac{\min_{1\le i\le h}\prod_{j=1}^{h-1}f_{j,i}}
 {\prod_{j=1}^{h-1}p_j\log p_j},
\]
where $p_1<\cdots<p_{h-1}$ are odd primes at least $h$, the $f_{j,i}$ are positive integers, and $\sum_{i=1}^h f_{j,i}\le p_j$ for every $j$. For $h=1$ take the empty products and the maximum to be one. This is a positive finite optimization: the arithmetic--geometric mean bound on its numerator is $\prod_j(p_j/h)$, so comparison with any positive candidate bounds the primes in an optimizing tuple.

\begin{theorem}[Sharp fixed-template scale without a balanced two-coloring]\label{thm:template-nonbip-leading}
For every fixed $k\ge2$, put $h=\lfloor k/2\rfloor$. Then
\[
 E_k^{\rm nb}(N)=\gamma_h N(\log N)^h+
 O_k\bigl(N(\log N)^{h-1}\bigr).
\]
The same asymptotic formula holds when nonbipartiteness is replaced by the absence of a balanced proper two-coloring. In particular, for $h\ge3$ one has $\gamma_h=\lambda_h/(2h\log 2)$, while
\[
 \gamma_1=\frac1{2\log2},\qquad
 \gamma_2=\frac1{12\log2\log3}.
\]
Consequently, for $k\ge3$, every graph with at most $k$ templates and no balanced proper two-coloring has $o_k(N(\log N)^{k-1})$ edges as $N\to\infty$.
\end{theorem}
\begin{proof}
Suppose the graph has no balanced proper two-coloring. Take a minimum cover, and select the smaller of the two parity subcollections given by Theorem~\ref{thm:parity-separated-support}. It contains $t\le h$ templates, and its odd-prime support has size at most $t-1$. Including two, each template in this subcollection has support of size at most $t$. If $t<h$, if there are fewer than $h-1$ odd supporting primes, or if any one of the templates omits an odd supporting prime, the coordinatewise smooth-number bound~\eqref{eq:template-uniform-smooth} gives $O_k(N(\log N)^{h-1})$ edges. We may therefore assume $t=h$ and every one of these templates has the full support $S'=\{2,p_1,\ldots,p_{h-1}\}$.

At every odd supporting prime $p_j$, their forbidden sets are nonempty and pairwise disjoint. Indeed, if a residue obstructed two templates, the other $h-2$ templates could be obstructed independently on the other $h-2$ odd primes, contradicting coverage for this parity. Thus $p_j\ge h$, and their sizes satisfy the constraints in the definition of $\gamma_h$. Let $B=\prod_jp_j$ and $F_i=\prod_jf_{j,i}$.

For fixed support, edges with differences not divisible by $2B$ contribute only $O_{S'}(N(1+\log N)^{h-1})$, by restricting at least one exponent to zero. On every difference $d$ divisible by $2B$, the smaller offset in template $i$ belongs to at most $F_i$ classes modulo $2B$: it has the unique forbidden parity for that template and belongs to each of the selected forbidden sets at the odd primes. Hence there are at most $(F_i/(2B))(N-d)+O(B)$ such pairs. By~\eqref{eq:template-weighted-smooth}, now for the $h$ primes of $S'$, this gives
\[
 |E(G)|\le
 \frac{F_i}{2B h!\log2\prod_j\log p_j} N(\log N)^h
 +O_{S'}\bigl(N(1+\log N)^{h-1}\bigr).
\]
The minimum over these $h$ templates proves the coefficient bound for fixed support. It includes $h=1$, when the only support prime is two.

For the lower bound fix an optimizing tuple and put $a=\min_i F_i$, $m=\lfloor N/(2B)\rfloor$. Form $a$ disjoint graphs on $m$ consecutive indices, with differences supported by $S'$, together with $N-am$ isolated vertices. For each template index $i$, choose $a$ distinct product residues modulo $B$ from its forbidden sets at the odd primes. For each of the two possible starting parities, lift each chosen residue to the unique offset modulo $2B$ giving an odd actual label. On a distinguished graph use the progression with that lifted offset and common difference $2B$; assign all other offsets to the isolated vertices. Each such template has all nonisolated vertices odd for its chosen starting parity, and only the odd primes of $S'$ can obstruct it for that parity. Each odd prime obstructs at most one of the $h$ choices, so at least one of them is valid. This produces a cover of size at most $2h\le k$. The graph is nonbipartite once $m\ge3$, since indices $0,1,2$ induce a triangle. Its edge count is exactly $a$ times the weighted smooth-difference sum on $m$ indices. By~\eqref{eq:template-weighted-smooth} this is $\gamma_h N(\log N)^h+O_k(N(\log N)^{h-1})$.

It remains to justify uniformity of the upper bound when the support varies. If $h\ge2$, the estimate
\[
 \frac{|E(G)|}{N(\log N)^h}
 \le \left(\frac1{\log N}+\frac1{\log2}\right)
       \prod_{j=1}^{h-1}\left(\frac1{\log N}+\frac1{\log p_j}\right)
\]
follows from~\eqref{eq:template-uniform-smooth}. All factors are bounded by an absolute constant for large $N$. If any $p_j$ exceeds a sufficiently large fixed cutoff depending on $h$ and $\gamma_h$, the right side is less than $\gamma_h/2$ for all sufficiently large $N$. The lower construction rules out those supports for extremizers. Thus the fixed-support error terms are uniform over a finite set, proving the stated error bound. The case $h=1$ already has fixed support.

For $h\ge3$ the optimization is precisely that of Theorem~\ref{thm:template-leading-constant}, with the stated extra factor. For $h=2$ it reduces to maximizing $\lfloor p/2\rfloor/(p\log p)$ over odd primes. The value at three exceeds that at five since $5^5>3^6$; for $p\ge7$ the bound $1/(2\log7)<1/(3\log3)$ follows from $7^2>3^3$. The optimum is $p=3$, giving the displayed value.
\end{proof}

\begin{corollary}[Connected nonbipartite examples]\label{cor:template-nonbip-connected}
For fixed $k\ge2$ and $h=\lfloor k/2\rfloor$,
\[
 E_k^{\rm nb,conn}(N)\asymp_k N(\log N)^h.
\]
For $h=1,2,3$ the connected maximum also has leading coefficient $\gamma_h$ and error $O_k(N(\log N)^{h-1})$.
\end{corollary}
\begin{proof}
For $h\ge2$ use the connected rooted path-block construction in the proof of Theorem~\ref{thm:fixed-template-extremal}, with $h$ templates, $h-1$ odd primes $S$, and block order $L$. On the $m$ block roots include all edges whose differences of block indices have prime factors in $S\cup\{2\}$. The same $h$ templates cover every start after disregarding prime two, because only the odd coordinates in the original proof can now obstruct a template. This makes a connected core, containing a triangle when $m\ge3$. The padding remains a path at the last vertex; this last vertex always receives the greatest offset in the core. For $h=1$ take instead the dyadic distance graph on consecutive offsets and its identity template, ignoring prime two.

Apply the one-leaf corona from Theorem~\ref{thm:affine-rooted-products} to the core. Its proof gives two full templates for each relaxed template by the two choices of odd offsets in pairs. The corona remains connected and nonbipartite. To obtain any odd total order, take the core on $\lfloor N/2\rfloor$ vertices, attach one further leaf to its last vertex, and give this extra leaf the final label. That core vertex has the largest odd label among the first $2\lfloor N/2\rfloor$ labels, so its edge to the extra leaf is consecutive or an odd--odd difference two in both parity orientations. This preserves the template count. The smooth-difference asymptotic gives the desired order of growth; the upper bound is Theorem~\ref{thm:template-nonbip-leading}.

For $h=1$ the dyadic core and corona already have coefficient $\gamma_1$. For $h=2$, instead take path blocks of order three, with position zero their root. Use the identity local template and the template with offsets $(1,0,2)$ along each path. These use the same last offset and have distinct root residues zero and one modulo three; internal differences are one or two. Include all differences supported by $\{2,3\}$ on the block indices at their roots. Ignoring prime two, the two templates cover every start, including with the same consecutive padding. This places one full smooth-difference class per three core positions; taking the corona gives coefficient $1/(12\log2\log3)$. For $h=3$ use precisely the blocks and three permutations of Corollary~\ref{cor:three-template-leading}, with both distinguished positions joined across block indices using smooth differences supported by $\{2,3,7\}$. Ignoring two, the same forbidden residue table applies. The two full classes per twenty-one core positions, followed by the corona, give coefficient $\gamma_3$. All these counts use~\eqref{eq:template-weighted-smooth}, giving the same error order as in the upper bound.
\end{proof}

Thus the two successive budgets $2h$ and $2h+1$ have the same leading nonbipartite scale and coefficient, even though their unrestricted extremal scales differ by a logarithmic factor. For even $N$, their nonbipartite maxima in fact agree exactly whenever the admissible class is nonempty, by the evenness of the template count in Theorem~\ref{thm:parity-separated-support}. Theorem~\ref{thm:connect499} below obtains the exact connected leading coefficient for all $h$.

\begin{theorem}[Triangle-free and bipartite fixed-template extrema]\label{thm:template-triangle-bip-leading}
For $k=2$ we have
\[
 E_2^{\rm bip}(N)=\frac{N\log N}{3\log2}+O(N),
 \qquad
 E_2^{\triangle}(N)=\frac{N\log N}{3\log2}+O(N).
\]
Both formulas hold also under connectivity. For every fixed $k\ge3$ and all sufficiently large $N$, every extremizer for $E_k(N)$ or $E_k^{\rm conn}(N)$ admits a balanced proper two-coloring, and
\[
 E_k^{\rm bip}(N)=E_k^{\triangle}(N)=E_k(N),
 \qquad E_k^{\rm bip,conn}(N)=E_k^{\triangle,conn}(N)=E_k^{\rm conn}(N).
\]
\end{theorem}
\begin{proof}
For $k\ge3$, Theorem~\ref{thm:template-nonbip-leading} gives a strictly smaller logarithmic exponent for graphs without a balanced proper two-coloring than that of the connected lower constructions in Theorem~\ref{thm:fixed-template-extremal}. Every unrestricted or connected extremizer therefore has a balanced proper two-coloring for sufficiently large $N$. This proves the exact eventual equalities, not just equality of leading coefficients.

For $k=2$, a single template contributes at most $N-1$ edges. Otherwise the global prime-support bound gives a single prime $p$ in a minimum cover of size two. If $p$ is odd, choose the template with the smaller forbidden residue set, of size $f\le(p-1)/2$. For any supported difference $d=p^j$, $j\ge1$, the number of possible smaller offsets is at most $f\lceil(N-d)/p\rceil\le(N-d+p-1)/2\le N/2$. The unit differences contribute at most $N-1$. Thus, uniformly in odd $p$,
\[
 |E(G)|\le N-1+\frac{N\log N}{2\log3}.
\]
The latter leading coefficient is strictly less than $1/(3\log2)$ since $3^2>2^3$.

If $p=2$, choose the parity template with $m=\lfloor N/2\rfloor$ odd labels. Apart from consecutive-label edges, of which there are at most $N-1$, all edges join two odd labels. After scaling their offsets, they form a subgraph of the dyadic graph on $m$ consecutive indices. This graph has $F(m)$ edges, with $F(m)=m\log m/\log2+O(m)$ as in Section~\ref{nav:sec:two-template}. Consider all triangles of the form $i,i+2^j,i+2^{j+1}$ in the index interval. Their number is $F(m)-(m-1)$ for $m\ge1$. Each dyadic edge lies in at most three such triangles: once as the long edge and at most twice as a short edge. A triangle-free subgraph must omit at least one edge from each triangle. Its edge count is at most
\[
 F(m)-\frac{F(m)-(m-1)}3
 =\frac23F(m)+\frac{m-1}3.
\]
Including the unit differences in the full template gives the asserted upper bound.

For the lower construction cut the dyadic graph on $m$ indices between multiples of three and the other two residues. Every dyadic difference is nonzero modulo three; for each difference $d=2^j<m$ its crossing pairs number $2(m-d)/3+O(1)$. The resulting bipartite graph has $2F(m)/3+O(\log(2m))$ edges. It is connected for $m\ge3$: vertices $3a,3a+1,3a+2,3a+3$ when present are linked through the unit and distance-two edges, and a final one or two vertices are adjacent to the last multiple of three. Take its one-leaf corona, using the two parity templates assigning the odd labels to the core in consecutive order and their consecutive partners to the leaves. If $N=2m+1$ attach one more leaf at the final core vertex and give it the final label, as in Corollary~\ref{cor:template-nonbip-connected}. This is connected, bipartite, and has at most two templates. Its edge count is $N\log N/(3\log2)+O(N)$. The triangle-free upper bound and the connected bipartite lower bound finish all four assertions.
\end{proof}

For two templates, restricting to triangle-free graphs reduces the unrestricted leading coefficient by a factor of $2/3$. This loss disappears entirely at sufficiently large order for each fixed budget of at least three templates. In the two-template triangle-free problem, any sequence attaining the sharp leading coefficient must use support prime two for sufficiently large orders, by the strict gap for odd support primes. In the corresponding odd-label dyadic graph, all but $o(N\log N)$ of the displayed arithmetic triangles have exactly one missing edge: the number of missing edges is $F(m)/3+o(N\log N)$, and counting their incidences with the triangles gives this conclusion.

\section{Edge density and necessary template complexity}\label{nav:sec:density-template}
\label{sec:density-template-complexity}
The preceding theorem concerns a fixed number of templates. We now derive a uniform tradeoff, with an absolute constant, which is useful even when the number of templates grows rapidly with the order of the graph.

\begin{theorem}[Density--template tradeoff]\label{thm:density-template}
There is an absolute constant $C$ such that every uniformly prime graph $G$ of order $N\ge3$ satisfies
\[
 |E(G)|\le C\frac{N^2}{\log N}\log\bigl(2+\log\tau(G)\bigr).
\]
In particular, if $|E(G)|\ge cN^2$ along a family of uniformly prime graphs for some $c>0$, then $\tau(G)\ge\exp(N^{c_1})$ for all sufficiently large $N$ in that family, with $c_1>0$ depending only on $c$.
\end{theorem}
\begin{proof}
Write $k=\tau(G)$ and take a covering collection of $k$ templates. Since the validity sets cover the full residue product modulo $\Pi_{<N}$, at least one template $s$ is valid on a proportion at least $1/k$ of that product. With the notation of Section~\ref{sec:template-prime-support}, put $R_p=R_p(s)$ and $f_p=|R_p|$. The Chinese remainder theorem yields
\[
 \prod_{p<N}(1-f_p/p)\ge 1/k,
 \qquad \sum_{p<N}f_p/p\le\log k,
 \tag{\ref{thm:density-template}a}\label{eq:template-mass}
\]
where the second inequality uses $-\log(1-x)\ge x$ for $0\le x<1$.

Consider ordered pairs of offsets $(i,j)$ with $0\le i,j<N$. For each prime $p<N$, let $\mathcal A_p$ consist of those pairs with $i\equiv j\pmod p$ and $i\bmod p\notin R_p$. No edge pair under $s$ belongs to any $\mathcal A_p$. If $d$ is squarefree and composed of such primes, the intersection $\mathcal A_d=\bigcap_{p\mid d}\mathcal A_p$ consists of pairs lying in a common residue class modulo $d$, with precisely $h(d)=\prod_{p\mid d}(p-f_p)$ possible common classes. Each class has $N/d+O(1)$ offsets. Thus, uniformly in the forbidden sets,
\[
 |\mathcal A_d|=N^2g(d)+O(N+d),\qquad
 g(d)=\prod_{p\mid d}\frac{p-f_p}{p^2}.
\]
Here the error bound follows from $h(d)\le d$, by squaring the number of offsets in each class and summing. Also $0\le g(p)\le1/p$. Hence the dimension-one upper bound of the fundamental lemma of the combinatorial sieve applies (see~\cite{HalberstamRichert1974}): the local product ratios $\prod_{w\le p\le z}(1-g(p))^{-1}$ are bounded by the corresponding dimension-one ratios for $g(p)=1/p$, by Mertens' estimate. Use a level of distribution $D=N^{1/2}$ and a sifting range $z=N^\delta$ for a sufficiently small fixed absolute $\delta>0$, so the ratio $\log D/\log z$ is a sufficiently large constant. The sieve upper bound, with the sum of the absolute remainder terms for squarefree $d\le D$, gives
\[
 2|E(G)|\le N^2\,O\left(\prod_{p\le z}(1-g(p))\right)+O(N^{3/2}).
 \tag{\ref{thm:density-template}b}\label{eq:template-sieve}
\]
This is the set-system formulation of the combinatorial sieve; alternatively, assign to each pair the product of the primes in the sifting range for which it belongs to the indicated subset, and count these products with multiplicity. Indeed, the total remainder is $O(\sum_{d\le D}(N+d))=O(N^{3/2})$. The constants are absolute because the sieve dimension and distribution level are fixed. The diagonal pairs, whether or not they survive the sieve, do not affect the upper bound for the edge count.

Factor the sieve product as
\[
 \prod_{p\le z}(1-g(p))
 =\prod_{p\le z}(1-1/p)
  \prod_{p\le z}\left(1+\frac{f_p}{p(p-1)}\right).
\]
Set $A=2+\log k$. For the primes $p\le A$ the second product is at most $\prod_{p\le A}(1-1/p)^{-1}\ll\log A$. For $p>A$, the logarithm of the remaining product is at most
\[
 \sum_{p>A,\ p\le z}\frac{f_p}{p(p-1)}
 \le \frac{\log k}{A-1}\le1
\]
by~\eqref{eq:template-mass}. The first product is $O(1/\log z)=O(1/\log N)$. Substitution into~\eqref{eq:template-sieve}, and enlargement of the constant to cover bounded $N$, proves the bound. If $|E(G)|\ge cN^2$, it follows that $\log(2+\log k)\ge (c/C)\log N$, and therefore $\log k\ge N^{c/C}-2$. For sufficiently large $N$ this is at least $N^{c_1}$ for any fixed $c_1\in(0,c/C)$.
\end{proof}

\begin{corollary}
For any fixed $A>0$, families satisfying $\tau(G)\le N^A$ have
\[|E(G)|=O_A(N^2\log\log N/\log N).\]
More generally, if $\log\log(3+\tau(G))=o(\log N)$ along a family, then its edge density tends to zero.
\end{corollary}
\begin{proof}
Substitute the respective estimates into Theorem~\ref{thm:density-template}.
\end{proof}

The smooth-difference restriction imposes quantitative lower bounds on supporting primes and template complexity at almost quadratic densities. We use the classical uniform estimates for smooth integers~\cite[Section~1]{HildebrandTenenbaum1993}.

\begin{theorem}[Prime support and template complexity of almost quadratic families]\label{thm:template-nearquadratic-growth}
Fix $A>0$ and $c>0$. If graphs $G_N$ of order $N$ satisfy $|E(G_N)|\ge cN^2/(\log N)^A$ along a sequence of orders tending to infinity, then
\[
 \liminf_{N\to\infty}
 \frac{\log(1+\sigma(G_N))\,\log\log N}{\log N\,\log\log\log N}\ge\frac1A,
\]
where the limit inferior is taken over that sequence. For uniformly prime graphs the same bound holds with $\tau(G_N)$ in place of $1+\sigma(G_N)$.
\end{theorem}
\begin{proof}
Set $L=\log N$, $\ell=\log\log N$ and $\ell_2=\log\log\log N$. Suppose the first claimed limit inferior were less than $1/A$. Then there exist constants $0<b<b'<1/A$ and infinitely many orders in the given sequence with $k=1+\sigma(G_N)\le\exp(b L\ell_2/\ell)$. For large such orders $k\ge2$ by the edge hypothesis. By the prime number theorem, $p_{k-1}\ll k\log(2k)$, so
\[
 p_{k-1}\le y:=\exp(b' L\ell_2/\ell)
\]
for all sufficiently large orders in this subsequence. The single-template form of Corollary~\ref{cor:template-smooth-edge} bounds the edge count by $N\Psi(N,y)$. Put $u=L/\log y=\ell/(b'\ell_2)$. The uniform Dickman--de Bruijn estimate applies in this range: for example, the range $1\le u\le(\log y)^{1/2}$ is valid by the classical uniform estimate, and our $u$ is in it for large $N$. We have
\[
 \Psi(N,y)=N\rho(u)(1+o(1)),\qquad
 \log\rho(u)=-(1+o(1))u\log u,
\]
where $\rho$ is the Dickman function. Since $u\log u=(1/b'+o(1))\ell$, it follows that
\[
 \Psi(N,y)=N(\log N)^{-1/b'+o(1)}=o\bigl(N/(\log N)^A\bigr).
\]
This contradicts the assumed edge count by the smooth-difference edge bound. Hence the first limit inferior inequality holds, and the template bound follows from $\tau(G)\ge1+\sigma(G)$. The single-template support bound is an additional restriction even when no cover size is specified.
\end{proof}

The smooth-number argument constrains the prime support of every individual template for dense graphs. The density--template tradeoff constrains the size of an entire cover more strongly; the new connected constructions yield the following consequence.

\begin{corollary}[Template cost of prescribed sparse-density constructions]\label{cor:grouped-template-complexity}
For each fixed $0<\varepsilon<\varepsilon_*$, any sequence of uniformly prime graphs of order $N$ with $e(G_N)\ge c_0N^2/(\log N)^{1-\varepsilon}$ for a fixed $c_0>0$ has
\[
 \tau(G_N)\ge\exp\!\left(\exp(c_1(\log N)^\varepsilon)\right)
\]
for a positive constant $c_1$ and all sufficiently large $N$. In particular this applies to the grouped constructions of Theorem~\ref{thm:grouped-extremal}.
\end{corollary}
\begin{proof}
Theorem~\ref{thm:density-template} gives $\log(2+\log\tau(G_N))\ge(c_0/C)(\log N)^\varepsilon$; exponentiate twice, decreasing the positive constant to absorb the additive two.
\end{proof}

\subsection{Large-prime mass and density-dependent template scales}

The number of supporting primes alone counts only which coordinates occur in a template. The measure of its valid starts also detects how many residues are forbidden at each coordinate. Edges with a large prime factor in their offset difference give a particularly efficient lower bound on this measure loss.

For $N\ge3$, $2\le y<N$, let
\[
 S(N,y)=\sum_{\substack{1\le d<N\\P^+(d)\le y}}(N-d),
\]
where $P^+(d)$ is the largest prime factor of $d>1$ and $P^+(1)=1$. Thus $S(N,y)$ is the number of unordered offset pairs whose difference is $y$-smooth. In particular $S(N,y)\le N\Psi(N,y)$.

\begin{theorem}[Large-prime mass bound for template covers]\label{thm:template-large-prime-mass}
Every uniformly prime graph $G$ of order $N\ge3$ and size $m$ satisfies, for every $2\le y<N$,
\[
 \boxed{\displaystyle
 \log\tau(G)\ge \frac{2y}{N(N+y)}\bigl(m-S(N,y)\bigr)_+ .}
\]
Equivalently,
\[
 m\le S(N,y)+\frac{N(N+y)}{2y}\log\tau(G).
\]
\end{theorem}
\begin{proof}
Fix any offset template $s$ and put $f_p=|R_p(s)|$, in the notation of Definition~\ref{def:prime-support}. The number of its edge differences that are $y$-smooth is at most $S(N,y)$. Every other edge has a prime factor $p>y$ in its difference and hence lies in a residue class of offsets belonging to $R_p(s)$. Such a residue class contains at most $\lceil N/p\rceil$ offsets. Counting the remaining edges, with possible multiplicity over primes, gives
\[
 \begin{aligned}
 m-S(N,y)
 &\le \sum_{y<p<N} f_p\binom{\lceil N/p\rceil}{2}\\
 &\le \frac{N(N+y)}{2y}\sum_{y<p<N}\frac{f_p}{p}.
 \end{aligned}
\]
Indeed $\binom{\lceil N/p\rceil}{2}\le\tfrac12(N/p+1)(N/p)$, and $(N+p)/p\le (N+y)/y$ for $p>y$. The right-hand side is nonnegative, so the same inequality holds with the positive part of the left-hand side.

By the Chinese remainder theorem the fraction $D(s)$ of valid starts of $s$ in the full period equals $\prod_{p<N}(1-f_p/p)$. It is zero if a coordinate is entirely forbidden; otherwise $-\log D(s)\ge\sum_{p<N}f_p/p$. In either case the preceding bound implies
\[
 D(s)\le \exp\left(-\frac{2y}{N(N+y)}(m-S(N,y))_+\right).
\]
The union of the validity sets of a minimal cover has measure one. Its measure is at most the sum of the measures of its templates, proving the result. The bound applies even to a template whose support is not restricted in advance.
\end{proof}

\begin{theorem}[Template lower bound at almost quadratic density]\label{thm:template-triple-log-exact}
Fix $A,c>0$. For any sequence of uniformly prime graphs $G_N$ with $|V(G_N)|=N$ and $|E(G_N)|\ge cN^2/(\log N)^A$ as $N\to\infty$ along the sequence,
\[
 \liminf_{N\to\infty}
 \frac{\log\log\tau(G_N)\,\log\log N}
 {\log N\,\log\log\log N}\ge\frac1A.
\]
\end{theorem}
\begin{proof}
Write $L=\log N$, $\ell=\log L$, and $\ell_2=\log\ell$. Fix $0<b<1/A$ and set $y=\exp(bL\ell_2/\ell)$. With $u=L/\log y=\ell/(b\ell_2)$, the uniform smooth-integer estimate of Hildebrand and Tenenbaum~\cite[Corollary~1.3]{HildebrandTenenbaum1993} gives $\Psi(N,y)=N\exp(-(1+o(1))u\log u)$: both $u,y$ tend to infinity and $u\le y^{1/2}$ for large $N$. Since $u\log u=(1/b+o(1))\ell$, we obtain
\[
 S(N,y)\le N\Psi(N,y)=N^2(\log N)^{-1/b+o(1)}
 =o(N^2/(\log N)^A).
\]
Thus Theorem~\ref{thm:template-large-prime-mass}, with $y=o(N)$, implies $\log\tau(G_N)\gg y/(\log N)^A$. Taking logarithms,
\[
 \log\log\tau(G_N)\ge bL\ell_2/\ell-A\ell+O(1).
\]
Divide by $L\ell_2/\ell$ and let $b$ increase to $1/A$. This proves the first bound and in particular ensures that the iterated logarithms are defined for all sufficiently large orders in the sequence.
\end{proof}

\begin{corollary}[Stretched-exponential density bound for small template budgets]\label{cor:template-stretched-density}
Let $G_N$ be uniformly prime graphs of order $N$ and put $R_N=\sqrt{\log N\log\log N}$. If, for a fixed $c\ge0$,
\[
 \limsup_{N\to\infty}\frac{\log\log(3+\tau(G_N))}{R_N}\le c,
\]
then
\[
 |E(G_N)|\le N^2\exp\left[-\left(
 \frac{\sqrt{c^2+2}-c}{2}-o(1)\right)R_N\right].
\]
In particular every polynomial template budget $\tau(G_N)\le N^B$ with fixed $B>0$ satisfies
\[
 |E(G_N)|\le N^2\exp\left[-\left(\frac1{\sqrt2}-o(1)\right)
 \sqrt{\log N\log\log N}\right].
\]
\end{corollary}
\begin{proof}
Set $y=\exp(t R_N)$ for a fixed $t>c$. The same uniform estimate for smooth integers applies, since $u=\log N/\log y=t^{-1}\sqrt{\log N/\log\log N}$ tends to infinity and is at most $y^{1/2}$. We have $u\log u=(1/(2t)+o(1))R_N$, giving $S(N,y)/N^2\le\exp[-(1/(2t)+o(1))R_N]$. The second term in the upper bound of Theorem~\ref{thm:template-large-prime-mass}, divided by $N^2$, is at most $\exp[-(t-c-o(1))R_N]$. Choose the positive solution $t=(c+\sqrt{c^2+2})/2$ of $t-c=1/(2t)$. Summing the two bounds preserves their common leading exponent. The polynomial case has $c=0$.
\end{proof}

\begin{theorem}[Coprime smooth-difference bound]\label{thm:coprime-smooth-envelope}
Let $c_0=3/\pi^2$ and $\rho$ be the Dickman function, with $\rho(u)=1$ for $0\le u\le1$. For every fixed $0<\eta<1$, uniformly for $N^\eta\le y<N$ and uniformly over all intervals $I$ of $N$ consecutive positive integers,
\[
 \#\{\{x,z\}\subset I:\gcd(x,z)=1,\ P^+(|x-z|)\le y\}
 =c_0N^2\rho\left(\frac{\log N}{\log y}\right)
   +O_\eta\left(\frac{N^2}{\log N}\right).
\]
In particular, every uniformly prime graph $G$ of order $N$ and size $m$ satisfies
\[
 \boxed{\displaystyle
 \frac{m}{N^2}\le
 c_0\rho\left(\frac{\log N}{\log y}\right)
 +\frac{N+y}{2Ny}\log\tau(G)+O_\eta(1/\log N).}
 \tag{\ref{thm:coprime-smooth-envelope}a}\label{eq:coprime-smooth-envelope}
\]
\end{theorem}
\begin{proof}
For any fixed difference $1\le d<N$, the permissible smaller endpoints lie in an interval of length $N-d$ and must be coprime to $d$. By inclusion--exclusion their number is
\[
 (N-d)\frac{\varphi(d)}d+O(2^{\omega(d)}),
\]
uniformly in the interval start. Here $\omega(d)$ counts distinct prime factors. Since $2^{\omega(d)}\le\sum_{e\mid d}1$, the sum of these errors over all differences is $O(N\log(2N))$. Consequently the desired count is
\[
 W(N,y)+O(N\log(2N)),\qquad
 W(N,y)=\sum_{\substack{d<N\\P^+(d)\le y}}(N-d)\frac{\varphi(d)}d .
\]

To evaluate the weighted sum, put $A(x,y)=\sum_{d\le x,\ P^+(d)\le y}\varphi(d)/d$ for $1\le x\le N$. The identity $\varphi(d)/d=\sum_{e\mid d}\mu(e)/e$ gives
\[
 A(x,y)=\sum_{\substack{e\le x\\P^+(e)\le y}}\frac{\mu(e)}e\Psi(x/e,y).
\]
For $1\le t\le N$, $y\ge N^\eta$, the bounded-$u$ case of the uniform Dickman estimate
(\cite[Theorem~1.1, equation (1.8)]{HildebrandTenenbaum1993}) gives
\[
 \Psi(t,y)=t\rho(\log t/\log y)+O_\eta(t/\log N+1).
\]
When $t<y$ this holds directly since $\Psi(t,y)=\lfloor t\rfloor$.
The Dickman function is Lipschitz with constant one on $[0,\infty)$: it is constant up to one and for $u>1$ its derivative is $-\rho(u-1)/u$. Replacing $\rho(\log(x/e)/\log y)$ by $\rho(\log x/\log y)$ in the main sum therefore costs at most
\[
 \frac{x}{\log y}\sum_{e\ge1}\frac{\log e}{e^2}
 =O_\eta(x/\log N).
\]
The Dickman approximation errors sum to $O_\eta(x/\log N+\log(2x))$. Extending the remaining sum of $\mu(e)/e^2$ to all positive integers costs $O(1+x/y)$ after multiplication by $x$, since every excluded nonsmooth integer is bigger than $y$ and the other omissions are bigger than $x$. The full sum is $1/\zeta(2)=6/\pi^2$. Thus
\[
 A(x,y)=\frac{6}{\pi^2}x\rho(\log x/\log y)
 +O_\eta(x/\log N+\log(2x)).
\]
Sum over $x=j=1,\ldots,N-1$ to get $W(N,y)$. The Lipschitz estimate permits replacing the argument by $\log N/\log y$ with error at most
\[
 \frac{6}{\pi^2\log y}\sum_{j<N}j\log(N/j)
 =O_\eta(N^2/\log N).
\]
The sum of the other errors has the same order. Since $\sum_{j<N}j=N(N-1)/2$, the first assertion follows.

Finally write $k=\tau(G)$. Choose from a minimum cover a template valid on at least $1/k$ of the residue product. With $f_p$ the number of its forbidden offset residues modulo $p$, we have $\sum_p f_p/p\le\log k$ by the Chinese remainder product formula. Realize a valid residue vector by a positive start and use the chosen template there. Its edges of $y$-smooth difference are among the pairs counted in the first assertion. By the counting argument of Theorem~\ref{thm:template-large-prime-mass}, the remaining edges number at most $N(N+y)\sum_{p>y} f_p/p\,/ (2y)$. Combining proves~\eqref{eq:coprime-smooth-envelope}.
\end{proof}

\begin{corollary}[Coprimality-refined Dickman envelope]\label{cor:template-dickman-envelope}
Let $0\le\delta<1$ and let $G_N$ be uniformly prime graphs of order $N$ satisfying
\[
 \limsup_{N\to\infty}\frac{\log\log(3+\tau(G_N))}{\log N}\le\delta.
\]
Then
\[
 \boxed{\displaystyle
 \limsup_{N\to\infty}\frac{|E(G_N)|}{N^2}
 \le\frac{3}{\pi^2}\rho(1/\delta),}
\]
where the right side is interpreted as zero at $\delta=0$.
\end{corollary}
\begin{proof}
For any fixed $\delta<\alpha<1$ take $y=N^\alpha$ in Theorem~\ref{thm:coprime-smooth-envelope}. Then $y^{-1}\log\tau(G_N)=o(1)$, so the upper limit is at most $c_0\rho(1/\alpha)$. Let $\alpha$ decrease to $\delta$, using continuity of $\rho$ and $\rho(u)\to0$ as $u\to\infty$ for the zero case.
\end{proof}

\begin{corollary}[Quantitative complexity at positive density]\label{cor:inverse-coprime-dickman}
Let $c_0=3/\pi^2$ and fix $0<b_*\le1$. For a uniformly prime graph $G$ of order $N$ and size $m$, suppose
\[
 b=\min\{1,m/(c_0N^2)\}\ge b_*.
\]
Define $\beta\in(0,1]$ uniquely by $\rho(1/\beta)=b$.
Then, uniformly in this range for all sufficiently large $N$,
\[
 \boxed{\displaystyle\log\tau(G)\gg_{b_*}\frac{N^\beta}{\log N}.}
\]
In particular, put $\Delta=(1-m/(c_0N^2))_+$. For $0\le\Delta\le\tfrac12$,
\[
 \log\tau(G)\gg\frac{N^{e^{-\Delta}}}{\log N}.
\]
Thus attaining the unrestricted extremal density asymptotically forces
$\log\log\tau(G_N)/\log N\to1$. If additionally
$\Delta=O(1/\log N)$ then $\log\tau(G)\gg N/\log N$, with the implicit constant allowed to depend on the constant in that additional hypothesis.
\end{corollary}
\begin{proof}
The Dickman function is strictly decreasing from one to zero on $[1,\infty)$, so the definition of $\beta$ is unambiguous and $\beta\ge\beta_*>0$, where $\rho(1/\beta_*)=b_*$. Put $\eta=\beta_*/2$ and let $C_\eta$ bound the absolute error constant in~\eqref{eq:coprime-smooth-envelope}. Write $L=\log N$ and choose $y=e^{-K}N^\beta$ with $K>0$ fixed below. For sufficiently large $N$ we have $N^\eta\le y<N$ uniformly in $\beta$. Let $u_0=1/\beta$ and $u_1=L/(\beta L-K)$. Then $1\le u_0<u_1\le1/\eta$ and $u_1-u_0\ge K/L$. Throughout $1<u\le1/\eta$, the value $-\rho'(u)=\rho(u-1)/u$ is bounded below by some $a_\eta>0$, by the positivity of $\rho$ at finite arguments. Hence
\[
 \rho(u_1)\le b-a_\eta K/L .
\]
Choose $K$ so $c_0 a_\eta K>C_\eta+1$. Since $m\ge c_0bN^2$, inequality~\eqref{eq:coprime-smooth-envelope} implies
\[
 \frac{N+y}{2Ny}\log\tau(G)\ge 1/L .
\]
As $(N+y)/(2N)\le1$, we obtain $\log\tau(G)\ge y/L=e^{-K}N^\beta/L$, as claimed. If $\Delta\le1/2$, then $b=1-\Delta\ge1/2>\rho(2)=1-\log2$; the formula $\rho(u)=1-\log u$ on $[1,2]$ gives $\beta=e^{-\Delta}$. If $\Delta=o(1)$ the lower double-logarithmic limit is one and the period bound supplies the upper limit. Finally if $\Delta\le A/L$ then $e^{-\Delta}L\ge L-A$, giving the last assertion. No assertion of attainability of the refined envelope at intermediate densities is made.
\end{proof}

Write $T(N)$, $T^{\rm conn}(N)$ and $T^{\rm bip,conn}(N)$ for the maxima of $\tau(G)$ over all uniformly prime, connected uniformly prime and connected bipartite uniformly prime graphs of order $N$, respectively.

\begin{theorem}[Exact double-logarithmic extremal template scale]\label{thm:template-double-log-density}
For every sequence of triangle-free uniformly prime graphs $G_N$ of order $N$ with $e(G_N)=(2/\pi^2+o(1))N^2$,
\[
 \lim_{N\to\infty}\frac{\log\log\tau(G_N)}{\log N}=1.
\]
Consequently each of the three extremal maxima
$T_0(N)\in\{T(N),T^{\rm conn}(N),T^{\rm bip,conn}(N)\}$ satisfies
\[
 \lim_{N\to\infty}\frac{\log\log T_0(N)}{\log N}=1,
 \qquad T_0(N)=\exp\bigl(N^{1+o(1)}\bigr).
\]
\end{theorem}
\begin{proof}
Fix $1/2<a<b<1$, and put $L_a=\log(b/a)>0$. We first show that in every interval of order $N$, all but at most $N/12$ of its odd labels have $\gg_a N$ coprime even neighbors whose difference has a prime factor greater than $N^a$ (the constant may depend on $a,b$).

Choose a fixed large prime cutoff $P_0$, and set
$V=\prod_{p\le P_0}(1-1/p)$ and $\xi=\min(V,L_a)/4$.
The sum, over all interval labels $x$, of
$\sum_{P_0<q<N,\,q\mid x}1/q$ is at most
$N\sum_{q>P_0}q^{-2}+\sum_{q<N}1/q\ll N/P_0+\log\log N$.
By Mertens' theorem $P_0\xi$ can be made arbitrarily large. Thus we can choose $P_0$ so that at most $N/12$ labels have reciprocal sum above $\xi$, uniformly for large $N$.

For any other odd label $x$, the primes $N^a<p\le N^b$ not dividing $x$ have reciprocal sum at least $L_a/2$ for large $N$, by Mertens' estimate and the reciprocal bound on the divisors of $x$. For each such prime take $m\le N/(3p)$ with $\gcd(m,x)=1$ and $m$ odd. In fact impose the stronger condition that $m$ avoid all primes at most $P_0$, and then discard multiples of the primes $q>P_0$ dividing $x$. If $H=\lfloor N/(3p)\rfloor$, fixed-period counting gives $(V+o(1))H$ candidates uniformly since $H\gg N^{1-b}$; the additional exclusions cost at most $H\xi+\pi(H)\le HV/4+o(H)$, since only primes at most $H$ can divide a candidate. There are therefore $\gg V N/p$ choices. Choose the same direction (positive or negative) for all differences $pm$, whichever side of $x$ inside the interval has length at least $(N-1)/2$. The resulting labels $x\pm pm$ are even, coprime to $x$ and distinct: the prime $p>N^a$ is the unique prime factor greater than $N^a$ in a difference at most $N/3$, because $a>1/2$. Summing over $p$ proves the asserted $\gg_a N$ neighbors.

By Theorem~\ref{thm:interval-triangle-stability}, any prime labeling of the near-extremal triangle-free graph gives an interval subgraph at edit distance $o(N^2)$ from a cut $C_I(A)$ with $e(H_I[A])=o(N^2)$. Theorem~\ref{thm:odd-sparse-set-stability} gives $|A|\le N/6+o(N)$. This cut includes every coprime even neighbor of every odd label outside $A$. There are $N/3-o(N)$ such odd labels, of which at most $N/12$ fail the preceding neighbor bound. Hence it has $\gg_a N^2$ edges with a prime factor greater than $N^a$ in their difference. Removing $o(N^2)$ edges preserves a positive such lower bound for $G_N$. The estimates apply to every valid prime labeling: if uniformity of the $o(N^2)$ stability conclusion failed, the contradicting sequence of starting integers and labeled graphs would contradict the uniform theorem.

Consider now any offset template $s$ for $G_N$. If it has no valid start, its validity measure is zero. Otherwise apply the preceding argument at a valid start. Differences do not change with translation, so the template has at least $c_a N^2$ edge differences not $N^a$-smooth for a constant $c_a>0$. The counting argument in the proof of Theorem~\ref{thm:template-large-prime-mass}, now with that actual nonsmooth edge count in place of the bound $e(G)-S(N,y)$ and $y=N^a$, gives
\[
 \sum_{p>y}\frac{|R_p(s)|}{p}\ge
 \frac{2y}{N(N+y)}c_a N^2\gg_a N^a.
\]
The Chinese remainder validity product is at most $\exp(-c'_aN^a)$. Since a cover must cover the full period, $\tau(G_N)\ge\exp(c'_aN^a)$. Let $a$ tend to one from below. The primorial period upper bound $\log\tau(G_N)\le(1+o(1))N$ gives the matching upper limit. Finally Corollary~\ref{cor:actual-upg-density} supplies near-extremal connected bipartite uniformly prime graphs at every large order, so the triple of extremal maxima is squeezed between their lower bound and the common period upper bound.
\end{proof}

\section{Algebraic upper bounds using private starts}\label{nav:sec:template-algebraic-upper}

The period bound treats all residue choices as potentially different. In fact the offsets $0,\ldots,N-1$ contain two members of the same residue class modulo $p$ only in
\[
 D_p=\{0,\ldots,d_p-1\},\qquad d_p=\min(p,N-p)\quad(p<N).
\]
We can restrict the covering problem to these active residue sets. For sparse graphs, a degree bound on polynomial representatives of the template validity sets substantially improves the resulting product bound.

\begin{theorem}[Active-residue and polynomial-dimension upper bounds]\label{thm:template-polynomial-upper}
For an $N$-vertex uniformly prime graph $G$ of size $m$, let $\mathcal P=\{p<N:p\text{ prime}\}$, $\mathcal L=\{p\in\mathcal P:p>\sqrt{N-1}\}$ and $r=|\mathcal L|$. Then
\[
 \boxed{\displaystyle
 \tau(G)\le
 \left(\prod_{p\in\mathcal P\setminus\mathcal L}d_p\right)
 \#\left\{(j_p)_{p\in\mathcal L}:0\le j_p<d_p,
 \ \sum_{p\in\mathcal L}j_p\le m\right\}.}
\]
In particular,
\[
 \tau(G)\le\min\left\{
 \prod_{p<N}d_p,\quad
 \binom{m+r}{r}\prod_{p\le\sqrt{N-1}}d_p\right\},
\]
with products over primes.
\end{theorem}
\begin{proof}
For every template $s$, the forbidden offset residues $R_p(s)$ are contained in $D_p$. Covering the active product $\Omega=\prod_p D_p$ suffices to cover all starts: for an arbitrary vector $x_p=-a\bmod p$, replace each inactive coordinate by any member of $D_p$. A template valid at the replaced vector is valid at the original one, since the inactive coordinates impose no restriction. Conversely covering all starts covers $\Omega$ by the Chinese remainder theorem.

Let $s_1,\ldots,s_k$ be a minimum cover. Each template has a private point in $\Omega$ at which all other templates are invalid: otherwise it could be removed without changing coverage of $\Omega$ and hence without changing full coverage. For each template form the polynomial over $\mathbb Q$
\[
 F_i((X_p)_p)=\prod_{p\in\mathcal P}\prod_{h\in R_p(s_i)}(X_p-h).
\]
The polynomial is nonzero at an active point exactly when the template is valid there. Evaluation of a linear combination at each private point shows that $F_1,\ldots,F_k$ are linearly independent. Moreover every coordinate degree $f_p=|R_p(s_i)|$ is at most $d_p-1$, since a template with an entirely forbidden active coordinate would have no private point.

Each positive edge difference is less than $N$ and has at most one prime factor exceeding $\sqrt{N-1}$. Each forbidden pair $(p,h)$ with $p\in\mathcal L$, $h\in R_p(s_i)$ has at least one edge witnessing it, and such an edge cannot witness two distinct pairs in this domain. Hence $\sum_{p\in\mathcal L} f_p\le m$. Every monomial in $F_i$ therefore has its small-prime exponents less than $d_p$, its large-prime exponents less than $d_p$, and total large-prime degree at most $m$. The number of such monomials bounds the dimension of their span and hence the size of the independent family. Dropping respectively the sum constraint or the large-coordinate caps gives the two simpler bounds, the latter by the stars-and-bars count. Empty products and the zero-dimensional count are one, so the statement also includes order two.
\end{proof}

\begin{corollary}[Universal period refinement and subexponential bounds for sparse graphs]\label{cor:template-sparse-upper}
For the unrestricted maximum $T(N)$,
\[
 \log T(N)\le \sum_{p<N}\log p-(\log2-o(1))\frac{N}{\log N}.
\]
For uniformly prime graphs $G_N$ with $m=|E(G_N)|=O(N(\log N)^B)$, where $B\ge0$ is fixed,
\[
 \boxed{\displaystyle
 \log\tau(G_N)\le (B+1+o(1))\frac{N\log\log N}{\log N}.}
\]
In particular this is subexponential for every uniformly prime tree. More generally if $m=O(N^{1+\delta})$ with $0\le\delta<1$, then $\log\tau(G_N)\le(\delta+o(1))N$.
\end{corollary}
\begin{proof}
The first bound of Theorem~\ref{thm:template-polynomial-upper} gives a logarithmic saving from the full period equal to $\sum_{N/2<p<N}\log(p/(N-p))$. For fixed $0<\eta<1/2$, restricting the sum to $p\le(1-\eta)N$ and using the prime number theorem gives a lower bound of $(N/\log N)(\int_{1/2}^{1-\eta}\log(x/(1-x))\,dx+o(1))$. Letting $\eta$ tend to zero gives the integral $\log2$ and the claimed saving.

For the second bound use $\log\prod_{p\le\sqrt{N-1}}d_p=O(\sqrt N)$ and $r=(1+o(1))N/\log N$. The elementary estimate $\binom{m+r}{r}\le(e(1+m/r))^r$ gives
\[
 \log\tau(G_N)\le O(\sqrt N)+r(1+\log(1+m/r)).
\]
For $m=O(N(\log N)^B)$ the last logarithm is at most $(B+1)\log\log N+O(1)$, proving the stated bound. For $m=O(N^{1+\delta})$ it is at most $\delta\log N+O(\log\log N)$, proving the final assertion.
\end{proof}

Theorem~\ref{thm:template-double-log-density} gives the exact double-logarithmic scale for the extremal maxima. The preceding density-dependent lower bounds and the subexponential upper bounds for sparse graphs address different restrictions on the individual graph.

\subsection{Small covers for linear-order induced hosts}

The coprime-selection argument for bounded degeneracy can be made economical in templates as well as labels. Instead of treating every large-prime residue as a separate branch, we use a random greedy selection determined by the small-prime residues, and compare its distribution with a second selection that avoids all conflicts. This comparison is needed because simply multiplying unconditional edge-success probabilities would not control the dependencies between greedy choices.

\begin{theorem}[Small covers of bounded-degeneracy injections]\label{thm:sampled-injection-cover}
Fix $D\ge1$ and the block, reduced-class and boundary parameters of Theorem~\ref{thm:degenerate-selection}. There is a constant $C$ depending only on these parameters and $D$ with the following property. Suppose $G$ is $D$-degenerate of order $n\ge1$, $N\ge Cn$, and the disjoint subintervals of the $N$ offsets and assignments of vertices to them are fixed as in that theorem. There exists a collection of at most
\[
 C N\exp\left(C\sqrt{\frac{n}{\log(2n)}}\right)
\]
injective offset maps $s:V(G)\to\{0,\ldots,N-1\}$ such that for every positive start $a$ at least one map supplies coprime labels $a+s(v)$ on the core edges, in the required blocks and reduced classes, avoiding the specified boundary positions.
\end{theorem}
\begin{proof}
Choose a large fixed cutoff $R\ge5$, to be specified, and a variable cutoff $R\le y<N$. For a label $x$ in $I=[a,a+N-1]$ write
\[
 U(x)=\sum_{\substack{R<p\le y\\p\mid x}}\frac1p,
 \qquad
 V(x)=\sum_{\substack{y<p<N\\p\mid x}}\frac1p
\]
where $p$ ranges over primes. By counting multiples, using $N/p+1\le2N/p$ for $p<N$ and the reciprocal-square prime estimate of Lemma~\ref{lem:rough-label-conflicts},
\begin{equation}\label{eq:sampled-cover-tail}
 \sum_{x\in I}U(x)\ll\frac{N}{R\log(2R)},
 \qquad
 \sum_{x\in I}V(x)\ll\frac{N}{y\log(2y)} .
\end{equation}
Both constants are absolute. In each prescribed trimmed block and class the number of $R$-rough labels is at least $cN/\log(2R)$ by Lemma~\ref{lem:interval-linear-sieve}, with $c$ independent of $R$ for sufficiently large $N$ (we can enlarge the lower bound on $N$ once $R$ is fixed). With a sufficiently large fixed $K$, retain all these candidates with $U(x)\le K/R$. By~\eqref{eq:sampled-cover-tail} the number discarded in the whole interval is at most $cN/(4\log(2R))$. A second pruning, by requiring also $V(x)\le K/R$, discards at most $O(NR/(Ky\log(2y)))\le cN/(4\log(2R))$, independently of $y$. Thus even the doubly pruned pool in each block has size at least $cN/(2\log(2R))$.

Order the vertices $v_1,\ldots,v_n$ by a fixed $D$-degeneracy ordering. For a fixed residue of $a$ modulo $\prod_{p\le y}p$ and the fixed class moduli, perform the following random choice, denoted by distribution $P$. At each step choose uniformly from the singly pruned pool in the prescribed block, excluding used offsets and labels sharing a prime at most $y$ with an earlier neighbor. Denote the available set by $A_i$. All computations for $P$ depend only on these small-start residues. For comparison, for each actual start $a$ define a second distribution $Q_a$: at each step choose uniformly from the available set $B_i\subseteq A_i$ obtained by additionally excluding labels with $V(x)>K/R$ and labels sharing a prime above $y$ with an earlier neighbor. These sets exclude conflicts between distinct labels; a prime $p\ge N$ cannot cause such a conflict.

Choose $R$ large, after fixing $K$, so that $4KD/R\le c/(8\log(2R))$, and take $N\ge Cn$ with $C$ large enough that $n\le cN/(8\log(2R))$. Under any prefix of $Q_a$ the previous labels have $U+V\le2K/R$. The count of labels conflicting with one such label is at most $2N(U+V)$ because all primes at most $R$ are excluded from every pool. At a step at most $D$ earlier neighbors exclude such labels, and at most $n-1$ offsets have been used. Hence $|B_i|\ge cN/(4\log(2R))$. Under any prefix of $P$ the same lower bound holds for $|A_i|$, using $U\le K/R$ and only primes up to $y$. In particular both procedures are well-defined and every outcome of $Q_a$ is a successful outcome in the support of $P$.

Put $t_i=|N_G(v_i)\cap\{v_1,\ldots,v_{i-1}\}|$. Let $x_i$ be the label picked at step $i$ under $Q_a$. Since $B_i$ has size $\gg_D N$ uniformly in every prefix,~\eqref{eq:sampled-cover-tail} implies
\[
 \mathbb E_{Q_a}[V(x_i)\mid x_1,\ldots,x_{i-1}]
 \ll_D \frac1{y\log(2y)} ,
\]
where constants may also depend on the fixed block parameters. The additional exclusions from $A_i$ to $B_i$ on a $Q_a$ prefix consist of the second pruning and at most $2NV(x_j)$ candidates per earlier neighbor $v_j$. Thus
\[
 \mathbb E_{Q_a}\log\frac{|A_i|}{|B_i|}
 \le \mathbb E_{Q_a}\frac{|A_i\setminus B_i|}{|B_i|}
 \ll_D\frac{1+t_i}{y\log(2y)} .
\]
The dependence between the steps causes no loss in this estimate because the conditional expectation bound applies to every prefix. Since $\sum_i t_i=|E(G)|\le Dn$, the sum of the right sides is $O_D(n/(y\log(2y)))$.

For an ordered tuple $\omega$ in the support of $Q_a$, the ratio $P(\omega)/Q_a(\omega)$ is the product of $|B_i|/|A_i|$ along that tuple. With $E_a$ denoting the successful tuples for start $a$, Jensen's inequality for the exponential function gives
\[
 P(E_a)\ge\mathbb E_{Q_a}\frac{P(\omega)}{Q_a(\omega)}
 \ge \exp\left(\mathbb E_{Q_a}\log\frac{P(\omega)}{Q_a(\omega)}\right)
 \ge\exp\left(-\frac{C_1 n}{y\log(2y)}\right)=:\rho.
\]
This lower bound is uniform over all starts with the specified small-prime residues. It is not an independence assumption about the coprimality events.

Let $M_0$ be the least common multiple of the fixed class moduli. All constraints on an injection, including the classes, are periodic in $a$ with period $M_0\Pi_{<N}$. There are at most $M_0\Pi_{<N}=\exp(O(N))$ full-start residues. For each residue modulo $M_0\prod_{p\le y}p$, draw $J=\lceil C_2N/\rho\rceil$ independent offset tuples from the corresponding distribution $P$. For any full-start residue the probability that none of its $J$ tuples succeeds is at most $(1-\rho)^J\le e^{-C_2N}$. The union bound, with $C_2$ large enough, shows that some finite collection covers every full-start residue. By the Chebyshev prime estimate there are at most $M_0\exp(O(y))$ small-start residues. Hence the number of maps in the collection is at most
\[
 C_3N\exp\left(O_D\left(y+\frac{n}{y\log(2y)}\right)\right).
\]
Choose $y=\max\{R,\sqrt{n/\log(2n)}\}$. Enlarging $C$ ensures $y<N$ and all previous lower-length conditions, even at bounded $n$. The quantity in parentheses is $O_D(1+\sqrt{n/\log(2n)})$, which proves the theorem.
\end{proof}

\begin{corollary}[Economical linear-order uniformly prime hosts]\label{cor:sampled-linear-host}
For every fixed $D\ge1$ there is a constant $C_D$ such that every connected $D$-degenerate graph $G$ on $n\ge2$ vertices has, at each order $N\ge C_Dn$, a connected uniformly prime induced host $H$ with
\[
 \tau(H)\le C_DN\exp\left(C_D\sqrt{\frac{n}{\log(2n)}}\right).
\]
The host has all the structural properties of Theorem~\ref{thm:polynomial-extension}, including no new cycles, exactly one added neighbor at each original vertex, and a freely prescribed exceptional root. In particular the host can be chosen of linear order and with
\[
 \log\tau(H)=O_D\left(\sqrt{\frac{n}{\log(2n)}}\right).
\]
\end{corollary}
\begin{proof}
For even $N$ use the fixed two-block construction of Theorem~\ref{thm:polynomial-extension}; its blocks, reduced classes $7\bmod30$ and $1\bmod4$, and four-position boundary exclusions satisfy the hypotheses of Theorem~\ref{thm:sampled-injection-cover}. Increase $C_D$ to ensure $N\ge8n+16$ and the requisite corona sizes. Each injected offset map extends to at most two complete offset templates, one for each starting parity for which it meets the block and class requirements. Indeed the paired-label partition is fixed by parity; the first-block ordering in Lemmas~\ref{lem:flexible-endpoint} and~\ref{lem:odd-leaf-root} is fixed once the distinguished root offset and parity are chosen. The root-pair deletions in the second block, consecutive partner assignments, remaining increasing odd-label order and bridge assignment are then fixed as well. These completions are valid for every start where the given injection meets its requirements and the parity agrees. Thus the sample-cover bound increases by at most a factor two. For odd $N$, use the even construction at $N-1$ and append the final label on the fixed extra pendant vertex as in Theorem~\ref{thm:polynomial-extension}; each template extends deterministically. Choose the constant for both orders. The asserted structural properties hold for the fixed host regardless of the chosen labels. Taking the smallest available even order $N=O_D(n)$ yields the last bound (the logarithmic prefactor is lower order).
\end{proof}

For $D$ fixed these hosts are sparse, but the general sparse-graph bound of Corollary~\ref{cor:template-sparse-upper} would give only $\log\tau(H)=O_D(n\log\log n/\log n)$ at linear order. The improvement holds for arbitrary connected bounded-degeneracy cores, including planar graphs, trees, and graphs of bounded degree, without restrictions on their bandwidth or maximum degree beyond degeneracy. In particular it gives economical cycle-preserving hosts even for cores for which the maximum degree tends to infinity. The probabilistic proof establishes existence of a finite set of offset maps, not a polynomial-time algorithm for listing a smallest cover. It gives no upper bound of this size for the template complexity of an arbitrary uniformly prime graph of bounded degeneracy without allowing the extension.

\section{Bounded prime support and economical hosts of bounded treewidth}\label{sec:bounded-support-hosts}

The order of an induced uniform host and its template complexity can be controlled simultaneously by first finding a smooth-difference embedding of the core. The embedding is not required to be induced in the corresponding arithmetic difference graph. This distinction is important when comparing the present construction with representations of graphs as induced difference graphs of $S$-units (Gy\H{o}ry, Hajdu and Tijdeman~\cite{GyoryHajduTijdeman2014}).

\begin{definition}[Prime-support size and induced-host template budget]\label{def:smooth-support-augmentation}
For a finite connected graph $G$, let $\sigma_\infty(G)$ be the least cardinality of a set $S$ of primes for which there is an injection $\lambda:V(G)\to\mathbb Z$ such that every prime factor of $|\lambda(u)-\lambda(v)|$, for $uv\in E(G)$, belongs to $S$. A difference of one is allowed for every $S$. Unlike the finite-offset support invariant $\sigma(G)$ of Chapter~\ref{nav:chap:templates}, this definition places no bound on the span; in particular $\sigma_\infty(G)\le\sigma(G)$. The span of the injection is $1+\max\lambda-\min\lambda$. Let $t_{\rm ind}(G)$ be the minimum of $\tau(H)$ over connected uniformly prime graphs $H$ containing $G$ as an induced subgraph.
\end{definition}

\begin{theorem}[Smooth-support transfer]\label{thm:smooth-support-transfer}
Suppose $G$ has an injection as in Definition~\ref{def:smooth-support-augmentation}, of span $M$ with prime set $S$. Put $Q=\prod_{p\in S\cup\{2,3,5\}}p$. There is a connected uniformly prime induced host $H$ of order $4QM$ with
\[
 \tau(H)\le 30\,3^{|S\setminus\{2,3,5\}|},\qquad
 \Delta(H)\le\max\{5,\Delta(G)+1\}.
\]
Each original vertex acquires exactly one neighbor and no new cycle is introduced. Consequently,
\[
 \sigma_\infty(G)+1\le t_{\rm ind}(G)\le 30\,3^{\sigma_\infty(G)}.
\]
In particular, a family has bounded induced-host template budget if and only if its prime-support sizes are bounded; the prime sets themselves need not be fixed throughout the family.
\end{theorem}
\begin{proof}
Translate the injection to have minimum zero. Put $L=4Q=2q$. At every position $i\in[0,M-1]$ place a separate corona $\mathcal C_q=P_q\circ K_1$ with backbone $z_0,\ldots,z_{q-1}$ and respective leaves $w_0,\ldots,w_{q-1}$. At occupied positions identify $w_{q-1}$ with the corresponding vertex of $G$, retaining exactly the original edges between these vertices. Each maximal run of unoccupied positions is preceded by an occupied position. Join its coronas in order, starting from that preceding occupied corona, using edges between the vertices $z_{q-2}$ of successive coronas. Do not join the run to the occupied position following it. The resulting graph is connected and every edge outside $G$ is a bridge; the degree and order bounds follow directly.

Given an interval starting at $a$, choose $e\in[Q,2Q-1]$ by the Chinese remainder theorem with
\[
 e\equiv7-a\pmod{30},\qquad e\bmod p\in\{0,1,2\},\quad e\not\equiv-a,-a-4\pmod p
 \quad(p\in S\setminus\{2,3,5\}).
\]
Put $x_i=a+Li+e$. Both $x_i$ and $x_i+4$ are coprime to $Q$; in particular $x_i\equiv7\pmod{30}$. By the bounds on $e$ the odd index of $x_i$ in its interval of length $L$ is between $1$ and $q-3$. Apply the deterministic construction of Lemma~\ref{lem:odd-leaf-root} to each interval: $w_{q-1}$ receives $x_i$ and $z_{q-2}$ receives $x_i+4$. The original edge differences are $L|\lambda(u)-\lambda(v)|$ and the edges joining consecutive coronas have difference $L$; all their prime factors divide $Q$, and their endpoints avoid those primes. The remaining edges are coprime by the lemma. This proves uniform primality. There are at most $30\,3^{|S\setminus\{2,3,5\}|}$ possible residues for $e$ modulo $Q$, hence as many possible values in its chosen interval. For fixed $e$, the parity of $a$ is determined, and the whole corona offset permutation is determined by $e$ and that parity, so each choice yields only one offset template.

For the lower bound restrict any template from a minimum cover of an induced host to the original vertices and apply Theorem~\ref{thm:template-support}. For the upper bound take an injection attaining $\sigma_\infty(G)$ and apply the construction.
\end{proof}

A tree partition of $G$ is a partition into nonempty bags indexed by the vertices of a tree $T$, such that edges of $G$ lie within bags or between bags at adjacent vertices of $T$. Its width is the maximum bag size. For a connected graph each tree edge supports at least one graph edge. The tree-partition-width theorem, first proved by a referee of Ding and Oporowski~\cite{DingOporowski1995} and sharpened by Wood~\cite{Wood2009}, gives width bounded in terms of treewidth and maximum degree. For a graph of maximum degree $\Delta$, the resulting indexing tree has maximum degree at most the width times $\Delta$.

\begin{lemma}[Nearly linear smooth span for tree partitions]\label{lem:tree-partition-smooth-span}
Fix positive integers $s,b$. Suppose a connected $n$-vertex graph has a tree partition of width at most $s$ whose tree has maximum degree at most $b$. For $0<\eta\le1$ it has a smooth-difference injection of span at most $C_{s,b}n^{1+\eta}/\eta$, with all edge-difference prime factors at most $C_{s,b}/\eta$.
\end{lemma}
\begin{proof}
Write $\alpha=1+\eta$ and choose the fixed integer $B=2(b+1)$. Root the partition tree $T$ arbitrarily, making a child with largest rooted subtree the heavy child at each nonleaf; all other children are light. Let $U_v$ be the union of the subtrees of light children of $v$, let $\ell_v=|U_v|$, and put $w_v=(1+\ell_v)^\alpha$.

In any rooted subtree with $k$ vertices, the sum of the $w_v$ is $O(k^\alpha/\eta)$ with an absolute constant. Indeed $w_v\le2^{\alpha-1}(1+\ell_v^\alpha)$. Charge $\ell_v^{\alpha-1}$ to each vertex of $U_v$ when $\ell_v>0$. Along the ancestors charging a given vertex, taken in descending order of height, successive subtree sizes fall by at least a factor two: entering a light child reduces the size to at most half. Each charge is at most the corresponding subtree size to the power $\eta$. The geometric series has ratio $2^{-\eta}$, so the charge to any one vertex is at most $k^\eta/(1-2^{-\eta})=O(k^\eta/\eta)$. Summing proves the assertion. Since $U_v$ is a disjoint union of rooted subtrees and $\alpha>1$, the same bound on its total weight is $O(\ell_v^\alpha/\eta)$.

Round upward to powers of $B$, writing $b_v=B^{\lceil\log_B w_v\rceil}$ and set
\[
 d_v=\max_{z\in V(T)}b_z B^{-\operatorname{dist}_T(v,z)}.
\]
Each $d_v$ is an integer power of $B$ at least $b_v\ge1$, and adjacent scales differ by at most a factor $B$. For every $z$, $\sum_{u\in V(T)}B^{-\operatorname{dist}_T(u,z)}$ is bounded by a constant $C_b$ depending only on $b$, since the number at distance $j$ is at most $b^j$. Consequently
\[
 \sum_v d_v\le C_b\sum_v b_v=O_b(n^\alpha/\eta),
 \qquad \sum_{u\in U_v}d_u=O_b(d_v/\eta).
\]
For the second bound, if $z\notin U_v$ the path from $z$ to any $u\in U_v$ goes through $v$, and its contribution to the maximum defining $d_u$ is at most $d_vB^{-\operatorname{dist}_T(v,u)}$. For $z\in U_v$ bound the maximum by a sum, which upon summing over $u$ contributes at most $C_b\sum_{z\in U_v}b_z=O_b(\ell_v^\alpha/\eta)=O_b(d_v/\eta)$.

List the bags in preorder with the heavy child visited last at each vertex. Starting with cursor zero, place the bag at $v$ at the first multiple $a_v$ of $d_v$ not below the cursor. Give its vertices the distinct labels $a_v+j d_v$, $0\le j<|\text{bag}(v)|$, and move the cursor to $a_v+s d_v$. The disjoint reserved intervals give injectivity, and the final cursor is at most $(s+1)\sum_vd_v=O_{s,b}(n^\alpha/\eta)$. For a parent $v$ and its child $u$, all intervening bags in this preorder are in $U_v$. Thus $a_u-a_v\le s d_v+(s+1)\sum_{z\in U_v}d_z+d_u=O_{s,b}(d_v/\eta)$. Any difference across these bags is positive in preorder, bounded above by $a_u-a_v+s d_u=O_{s,b}(d_v/\eta)$, and divisible by $\min(d_v,d_u)\ge d_v/B$. After division the positive integer quotient is $O_{s,b}(1/\eta)$. Within a bag a nonzero difference is $d_v$ times an integer at most $s-1$. Since the scales are powers of the fixed integer $B$, the asserted uniform prime cutoff follows, increasing $C_{s,b}$ if necessary. The argument includes a one-bag partition.
\end{proof}

\begin{theorem}[Small-template hosts for bounded treewidth and degree]\label{cor:treewidth-small-template-host}
Fix a treewidth bound $w$ and a maximum-degree bound $\Delta$. For every $\varepsilon>0$, every connected $n$-vertex graph $G$ of treewidth at most $w$ and maximum degree at most $\Delta$ has a connected uniformly prime induced host $H$ with
\[
 |V(H)|=O_{w,\Delta,\varepsilon}(n^{1+\varepsilon}),\qquad
 \tau(H)=O_{w,\Delta,\varepsilon}(1).
\]
There also exist such hosts, simultaneously satisfying
\[
 |V(H)|\le n\exp(O_{w,\Delta}(\sqrt{\log(2n)})),\qquad
 \tau(H)\le\exp(O_{w,\Delta}(\sqrt{\log(2n)})).
\]
In both constructions each core vertex gains exactly one neighbor, every new edge is a bridge, and $\Delta(H)\le\max\{5,\Delta+1\}$.
\end{theorem}
\begin{proof}
Use the tree-partition-width theorem to obtain bounds $s,b$ depending only on $w,\Delta$. Apply Lemma~\ref{lem:tree-partition-smooth-span} with $\eta=\min\{\varepsilon,1\}$ and then Theorem~\ref{thm:smooth-support-transfer}, taking $S$ to contain all primes up to $C_{s,b}/\eta$ (enlarged to at least five). For fixed $\eta$ the product $Q$ and the template bound are constants, giving the first conclusion. For the second conclusion take $\eta=1/\sqrt{\log(2n)}$ when $n\ge2$. The elementary Chebyshev estimate $\log Q=O_{s,b}(1/\eta)$ and the bound $|S|=O_{s,b}(1/\eta)$ give the simultaneous inequalities, since $n^\eta$, $1/\eta$ and $\exp(O_{s,b}(1/\eta))$ are all at most $\exp(O_{s,b}(\sqrt{\log(2n)}))$. For $n=1$ a fixed host suffices. All structural properties follow from the transfer construction.
\end{proof}

This conclusion concerns the host, not uniform primality of the core. It does not require bounded bandwidth, bipartiteness or dyadic embeddability. The linear-order bounded-degeneracy result of Corollary~\ref{cor:sampled-linear-host} is stronger in order but does not supply a constant template budget.

\subsection{Linear spans at bounded pathwidth and four-template tree hosts}

The preceding span argument loses a power of the order because a root--vertex path can contain arbitrarily many light edges. A bounded-pathwidth partition tree permits a different heavy-child choice. For trees themselves, a second argument uses the shrinking relative gaps between three-smooth numbers to obtain a fixed small template budget even at unbounded pathwidth.

\begin{lemma}[Bounded light depth]\label{lem:bounded-light-depth}
In a tree of pathwidth at most $k$, rooted at any prescribed vertex, it is possible to designate at most one heavy child per vertex so that every root--vertex path contains at most $2k$ light edges.
\end{lemma}
\begin{proof}
For $k=0$ the tree is a singleton. For $k\ge1$, use the path-separator characterization of tree pathwidth: there is a path $P$ such that each component of $T-V(P)$ has pathwidth at most $k-1$ (see Wood~\cite[Lemma~5]{Wood2026Pathwidth}). Let $r$ be the prescribed root and let $t$ be its entry vertex in $P$ (take $t=r$ when $r\in P$). Choose the path starting at $r$, following the unique path to $t$, and then following $P$ to one of its ends. Designate its edges heavy. Every remaining component is rooted at its vertex adjacent to this selected path. All components not meeting the unused arm of $P$ are subtrees of components of $T-V(P)$ and have pathwidth at most $k-1$. If the unused arm is nonempty, its component has that arm as a path starting at its attachment root; designate these edges heavy as well. Deleting this second path leaves only components of pathwidth at most $k-1$. Apply the induction hypothesis within all such smaller components, declaring edges entering them light. A descending path enters a smaller component after crossing at most two light edges, so the bound follows.
\end{proof}

\begin{lemma}[Linear smooth span for bounded light depth]\label{lem:linear-light-depth-span}
Fix integers $s,b\ge1$ and $h\ge0$. Let $G$ have a tree partition of width at most $s$, whose indexing tree has maximum degree at most $b$ and admits a rooted heavy-child choice of light depth at most $h$ as in Lemma~\ref{lem:bounded-light-depth}. Then $G$ admits a smooth-difference injection of span $O_{s,b,h}(|V(G)|)$ with prime factors of every edge difference bounded by a constant depending only on $s,b,h$.
\end{lemma}
\begin{proof}
Write $T$ for the indexing tree, and use the notation $U_v,\ell_v$ of Lemma~\ref{lem:tree-partition-smooth-span} with the present heavy-child choice. Now set $w_v=1+\ell_v$, with no exponent increment. In any rooted subtree $W$, the sum of $w_v$ over its vertices is at most $(1+h)|W|$: each vertex is counted once in the constant term, and at most $h$ times in sets $U_v$ of its ancestors. The same bound holds in a disjoint union of rooted subtrees, in particular in $U_v$. Set $B=2(b+1)$, $b_v=B^{\lceil\log_Bw_v\rceil}$ and $d_v=\max_z b_zB^{-\operatorname{dist}_T(v,z)}$ as before. These positive integral powers of $B$ still satisfy $B^{-1}\le d_u/d_v\le B$ on each tree edge. The geometric sum over distances gives
\[
 \sum_{v\in V(T)}d_v\le C_b\sum_{v\in V(T)}b_v=O_{b,h}(|V(T)|),
 \qquad
 \sum_{u\in U_v}d_u=O_{b,h}(d_v).
\]
For the local inequality, the contributions of $z\notin U_v$ to $d_u$ for $u\in U_v$ are at most $d_v B^{-\operatorname{dist}(v,u)}$. For $z\in U_v$, bound the maximum by the sum and then sum over $u$, obtaining at most $C_b\sum_{z\in U_v}b_z=O_{b,h}(\ell_v)$. Since $d_v\ge 1+\ell_v$, both contributions have the required bound.

Use the preorder and aligned bag intervals from Lemma~\ref{lem:tree-partition-smooth-span}, putting the heavy child last. The span is at most $(s+1)\sum_vd_v$. For a parent $v$ and its child $u$, all intervening bags lie in $U_v$; hence the difference between any labels in the two bags is at most $s d_v+(s+1)\sum_{z\in U_v}d_z+(s+1)d_u=O_{s,b,h}(d_v)$ and is a positive multiple of $\min(d_u,d_v)\ge d_v/B$. Its quotient is bounded in terms of $s,b,h$. Within a bag, each nonzero difference is $d_v$ times an integer at most $s-1$. Thus all differences are supported on the primes dividing $B$ together with primes at most a fixed bound. The bags are nonempty and disjoint, so $|V(T)|\le |V(G)|$.
\end{proof}

\begin{theorem}[Linear-order economical hosts at bounded pathwidth]\label{thm:linear-pathwidth-template-host}
Fix a pathwidth bound $k$ and a maximum-degree bound $\Delta$. Every connected graph $G$ of order $n$, pathwidth at most $k$, and maximum degree at most $\Delta$ has a connected uniformly prime induced host $H$ with
\[
 |V(H)|=O_{k,\Delta}(n),\qquad \tau(H)=O_{k,\Delta}(1).
\]
Moreover, each original vertex gains exactly one neighbor, every new edge is a bridge, and $\Delta(H)\le\max\{5,\Delta+1\}$.
\end{theorem}
\begin{proof}
The singleton case is immediate from a fixed host. Otherwise apply Wood's pathwidth tree-partition theorem~\cite[Theorem~3]{Wood2026Pathwidth}: the partition width is at most $4\Delta(k+1)^2$, and the indexing tree has pathwidth at most $2k+1$. Delete any empty bags; because $G$ is connected, the occupied bags induce a connected subtree, and every remaining tree edge supports an edge of $G$. Its maximum degree is therefore at most the partition width times $\Delta$. Lemma~\ref{lem:bounded-light-depth} yields light depth at most $4k+2$, and Lemma~\ref{lem:linear-light-depth-span} yields a linear-span injection supported on a fixed finite prime set depending only on $k,\Delta$. Theorem~\ref{thm:smooth-support-transfer} now gives the host and the structural conclusions.
\end{proof}

This deduction uses the additional indexing-tree pathwidth bound in Wood's 2026 theorem, not merely the bounded-width tree-partition theorem for bounded treewidth. The conclusion applies even when bandwidth is unbounded. For instance the comb with a path of $m$ vertices and one attached path of $m-1$ new vertices at each backbone vertex has order $m^2$, pathwidth at most two, maximum degree three and diameter at most $3m-3$. Every bandwidth-$b$ ordering of a connected graph of diameter $d$ satisfies $n-1\le bd$ by following a shortest path between its two extreme vertices. Thus this comb has bandwidth $\Omega(m)$.

\begin{theorem}[Nearly linear three-smooth span for bounded-degree trees]\label{thm:three-smooth-tree-span}
There is an absolute constant $\beta\in(0,1)$ such that, for every fixed $\Delta$, every tree $T$ of order $n$ and maximum degree at most $\Delta$ has an injection into a positive integer interval of length
\[
 M\le n\exp\bigl(O_\Delta((\log(2n))^{1-\beta})\bigr),
\]
all of whose edge differences are of the form $2^a3^b$ with $a,b\ge0$. The root may be prescribed and assigned the smallest label.
\end{theorem}
\begin{proof}
For a positive integer $x$, let $R(x)$ be the least three-smooth number at least $x$. Tijdeman's upper gap theorem~\cite{Tijdeman1974SmoothGaps} for the primes two and three supplies an absolute $0<\beta<1$ and a constant $C$ such that
\[
 0\le R(x)-x\le C\frac{x}{(\log(2+x))^\beta}.
\]
Indeed apply his bound to the consecutive three-smooth numbers enclosing $x$, decreasing the positive gap exponent if necessary and enlarging $C$ for bounded $x$. The function $x/(\log(2+x))^\beta$ is increasing for $x\ge1$. We also have $R(x)\le2x$ by the powers of two.

Root the tree at the prescribed vertex. Recursively build for each rooted subtree $T_v$ an injection of span $M_v$ whose smallest label is zero at its root. A leaf has span one. Put the children in nondecreasing order of their subtree orders, with a largest child last, and write $c=1$ for the initial cursor. For each child $u$ in this order translate its entire injection so that its root is at $R(c)$, then update $c$ to $R(c)+M_u$. The final cursor is $M_v$. The intervals of different children are disjoint, avoid zero and each joining edge has three-smooth difference. Translating the final injection by one gives positive labels.

Write $L_v=\sum_{u\text{ light}} M_u$, declaring every child except the last light. Before any rounding, the cursor is at most $2^\Delta(1+L_v)$, since only light children have been placed before the final child and each update replaces $c$ by at most $2c+M_u$. There are at most $\Delta$ roundings at this vertex. The actual excess over $1+\sum_u M_u$ is the sum of the rounding gaps, at most
\[
 A_\Delta\frac{1+L_v}{(\log(2+L_v))^\beta}.
\]
Since $M_u\ge n_u:=|V(T_u)|$, this implies, after enlarging a constant $B_\Delta$,
\[
 M_v\le B_\Delta+\sum_{u\text{ heavy}}M_u+
 \sum_{u\text{ light}}\left(1+\frac{B_\Delta}{(\log(2+n_u))^\beta}\right)M_u.
\]
Unroll the inequality down the tree. Each vertex contributes at most $B_\Delta$ multiplied by the product of the factors on the light edges in its ancestral path. The sizes $n_u$ of the child subtrees at successive light edges decrease by at least a factor two, because the last child has maximum order. Thus at most one such size lies in each range $[2^j,2^{j+1})$. The logarithm of every product is at most
\[
 B_\Delta\sum_{0\le j\le\lfloor\log_2 n\rfloor}
 (\log(2+2^j))^{-\beta}
 =O_\Delta((\log(2n))^{1-\beta}).
\]
Summing the contributions of all $n$ vertices proves the bound.
\end{proof}

\begin{theorem}[A four-template transfer for three-smooth differences]\label{thm:four-template-three-smooth-transfer}
Suppose a connected graph $G$ of maximum degree $\Delta$ has an integer injection of span $M$ with every edge difference three-smooth. At every order $N\ge6M$ there exists a connected uniformly prime induced host $H$ of $G$ with $\tau(H)\le4$ and $\Delta(H)\le\Delta+3$. Every edge outside $G$ is a bridge, so if $G$ is a tree, $H$ is a tree.
\end{theorem}
\begin{proof}
Translate the injection to have minimum zero, and fill all vacant positions in $[0,M-1]$ with new vertices to make a graph $F$. For each maximal run of vacant positions add the consecutive-position path from its preceding occupied vertex through that run, adding no edge at its opposite end. The result is connected, still contains $G$ induced, has three-smooth edge differences, and each original vertex gains at most one neighbor. All new edges are bridges.

At each position $i$ of $F$ place a three-vertex path $x_i,y_i,z_i$ with one pendant leaf attached to each of its vertices, retaining the edges of $F$ between the vertices $x_i$. For $N=6M$ this defines the host. In a labeling interval starting at $a$, let $b$ denote the odd member of the first consecutive pair. The odd labels of block $i$ are $b+6i+2j$, $j=0,1,2$. Choose $r\in\{0,1\}$ so that $b+2r$ is not divisible by three, and assign to $x_i,y_i,z_i$ the odd labels in index order $(r,1-r,2)$ in every block. Assign the even member of each corresponding consecutive pair to its pendant leaf. Within blocks, backbone differences are two or four and leaf differences are one. Between blocks, edges of $F$ have label differences $6|i-j|$ and odd endpoints not divisible by three; these differences are three-smooth. All labels are used and all edges are coprime. For fixed starting parity and choice of $r$ the offset permutation is fixed, giving at most four templates.

The vertex $z_{M-1}$ always receives the largest odd label in the interval. For larger $N$, attach a path of length $N-6M$ there and use the subsequent integers in order on this path; its first edge has difference one or has odd endpoints differing by two. This adds no template. Degrees of original vertices have increased by at most three (at most one in $F$, followed by two in the block); vacant-position roots have degree at most four. If $n\ge2$, $\Delta\ge1$ makes four at most $\Delta+3$. If $n=1$, $M=1$ and the construction has maximum degree at most three. All other vertices have degree at most three. Only pendant trees have been added to $G$, which proves the bridge and inducedness assertions.
\end{proof}

\begin{corollary}[Four-template tree extensions of nearly linear order]\label{cor:four-template-near-linear-trees}
For every fixed maximum-degree bound $\Delta$, every tree of order $n$ and maximum degree at most $\Delta$ is an induced subtree of a uniformly prime tree $H$ with
\[
 |V(H)|\le n\exp\bigl(O_\Delta((\log(2n))^{1-\beta})\bigr)
 = n^{1+o(1)},\qquad
 \tau(H)\le4,\qquad \Delta(H)\le\Delta+3.
\]
There is such an extension at every larger prescribed order (with the same sufficient threshold).
\end{corollary}
\begin{proof}
Apply Theorems~\ref{thm:three-smooth-tree-span} and~\ref{thm:four-template-three-smooth-transfer}. The constant $\beta>0$ is absolute, and neither the prime support nor the template budget depends on the desired order exponent. The degree bound does not assert preservation of the exact degree of the input tree.
\end{proof}

\begin{corollary}[Linear-order parity-template tree hosts]\label{cor:linear-pathwidth-parity-trees}
For fixed $k,\Delta$, every $n$-vertex tree of pathwidth at most $k$ and maximum degree at most $\Delta$ has a dyadic (not necessarily induced) embedding of span $O_{k,\Delta}(n)$. It has induced uniformly prime tree extensions at every sufficiently large order $N\ge C_{k,\Delta}n$ with at most two templates and maximum degree at most $\max\{3,\Delta+2\}$.
\end{corollary}
\begin{proof}
Use the construction of Theorem~\ref{thm:three-smooth-tree-span}, but designate children by Lemma~\ref{lem:bounded-light-depth}, place the heavy child (when present) last, and round to the next power of two instead of the next three-smooth number. Since a rounding adds at most the current cursor, the same cursor argument gives
\[
 M_v\le C_\Delta+\sum_{u\text{ heavy}} M_u+
 C_\Delta\sum_{u\text{ light}}M_u
\]
after increasing $C_\Delta$. If no heavy child is designated, all children are light and this bound still holds. Unrolling, every vertex contributes at most $C_\Delta^{2k+1}$, giving linear span.
Fill gaps in this injection by unit-difference paths as in Theorem~\ref{thm:four-template-three-smooth-transfer}, so the resulting graph on $[0,M-1]$ is a tree of maximum degree at most $\max\{2,\Delta+1\}$. Its one-leaf corona is labeled on an arbitrary length-$2M$ interval by putting the odd member of the $i$th consecutive pair at core position $i$. All core differences are powers of two and all leaf differences are one. The two permutations depend only on starting parity. Attach a path at core position $M-1$ to realize any larger order; this vertex has no vacant-position path attached to its right and hence its degree, including the corona leaf and the extra path, is at most $\Delta+2$ (at most two in the singleton case). Its odd label is the largest odd integer in the initial interval, so the first new edge has difference one or two with odd endpoints. All added edges lie in attached trees.
\end{proof}

The four-template theorem differs from the two-template subcubic padding theorem (Corollary~\ref{cor:subcubic-parity-extension}): it allows four templates and a bounded degree increase but approaches linear order for every fixed input degree. At bounded pathwidth the two-template bound itself is compatible with linear order. The bounded-pathwidth theorem attains linear order and constant budget simultaneously for a broad class.

In the preceding bounded-treewidth and bounded-pathwidth host theorems, the degree bound cannot simply be deleted. There is an arithmetic obstruction already at treewidth (and pathwidth) two.

\begin{proposition}[Codegree obstruction to bounded template budgets]\label{prop:template-codegree}
For an integer injection with prime support $S$, two distinct vertices have at most $2^{16|S|+16}$ common neighbors. In particular, if a graph $G$ contains $K_{2,m}$ as a subgraph, then every uniformly prime host $H$ of $G$ satisfies
\[
 \tau(H)\ge \tfrac1{16}\log_2 m \qquad(m\ge1).
\]
Hence bounded treewidth alone does not imply bounded induced-host template budgets.
\end{proposition}
\begin{proof}
Let $a,b$ be the labels of the two vertices, $d=b-a\ne0$, and let $c$ range over labels of their common neighbors. Each gives a distinct solution
\[
 \left(\frac{c-a}{d},\frac{b-c}{d}\right)\in(\mathbb C^*)^2,\qquad x+y=1.
\]
The pairs belong to the multiplicative subgroup generated by $(p,1),(1,p)$ for $p\in S$, the two sign generators and $(d^{-1},d^{-1})$. Its rank is at most $2|S|+1$. The quantitative $S$-unit theorem of Beukers and Schlickewei~\cite{BeukersSchlickewei1996}, which bounds the number of solutions in a subgroup of rank $r$ by $2^{8(r+1)}$, gives the first claim. For a host with $\tau(H)=k$, use a member of a minimum cover and its global support of at most $k-1$ primes (Theorem~\ref{thm:template-support}). It follows that $m\le2^{16k}$. The graphs $K_{2,m}$ have treewidth at most two, proving the final assertion.
\end{proof}

\section{Large template complexity in trees and bounded-degree graphs}\label{nav:sec:template-trees}

The sparse upper bound does not imply that a bounded number of templates suffices for trees, or even for graphs of bounded maximum degree. We first give a tree construction in which the maximum degree is asymptotically as large as possible, then prove a different obstruction that remains effective when all degrees are bounded.

\begin{lemma}[Dyadic completion of a set of marked indices]\label{lem:marked-dyadic-completion}
Let $0\le j<m$ and let $B\subseteq\{0,\ldots,m-1\}$ be a set of marked indices. Suppose that
\[
 (|B|+1)(1+\log_2 m)\le k\le\min\{j,m-1-j\}
\]
for an integer $k$. There exists an increasing sequence of $2k+1$ indices containing $B\cup\{0,j,m-1\}$, with $j$ its central index, such that every consecutive difference is a power of two.
\end{lemma}
\begin{proof}
On the right of $j$, visit the marked indices in increasing order, including $m-1$ as the final target. Between successive targets (starting at $j$), express their positive difference in binary and take successive steps of sizes equal to its nonzero binary place values. Thus we obtain at most $(|B|+1)(1+\log_2 m)$ steps on this side, each a power of two. If fewer than $k$ steps have been taken, some step is at least two: otherwise the number of steps equals $m-1-j\ge k$. Replace such a step by two equal half-steps until there are exactly $k$ steps. The inserted indices do not displace any marked index. Reflect the same argument to the left of $j$, using endpoint zero. Joining the two lists at $j$ proves the assertion.
\end{proof}

\begin{theorem}[Uniformly prime trees of nearly maximal degree]\label{thm:upg-near-star}
For every sufficiently large integer $N$ there is a uniformly prime tree $T_N$ of order $N$ with
\[
 \boxed{\displaystyle \Delta(T_N)\ge N-O(\sqrt N\log N).}
\]
All vertices other than a designated center have degree at most three. In particular the maximum degree among order-$N$ uniformly prime trees is asymptotic to $N$.
\end{theorem}
\begin{proof}
Write $m=\lfloor N/2\rfloor$ and $k=\lceil C\sqrt N\log N\rceil$ with a sufficiently large absolute constant $C$. Construct a path of $2k+1$ vertices, attach one leaf to each of its vertices, and attach $2m-2(2k+1)$ further leaves to the central path vertex. If $N$ is odd, attach one more leaf to the right endpoint of the path. This is a fixed tree of order $N$, independent of the starting integer. For large $N$ the number of further leaves is nonnegative and the central degree is $2m-4k+1$; every other degree is at most three.

For any interval $I$ of $N$ consecutive positive integers, partition its first $2m$ labels into $m$ consecutive pairs, indexed from zero. Write $o_i$ for the odd member of pair $i$ and $e_i$ for its even member, so $o_i=o_0+2i$. Apply Lemma~\ref{lem:good-exceptional-roots} with one representative in the odd residue class in the middle third of the paired block (and no exterior demand). This supplies a label $x=o_j$ having at most $K\sqrt N$ noncoprime neighbors among the other labels of $I$. Here $j$ and $m-1-j$ are both $\gg N$. Mark every pair containing a label other than $x$ that is not coprime to $x$. There are at most $K\sqrt N$ marked indices. With the chosen sufficiently large $C$, Lemma~\ref{lem:marked-dyadic-completion} applies.

Assign the odd members of the selected $2k+1$ pairs to the path in their increasing order, with $x$ at its center; assign their even partners to their corresponding pendant leaves. Each path edge joins odd labels whose difference is a power of two, and each partner edge uses consecutive labels. Assign the labels of every unselected pair to the further leaves at the center. All are coprime to $x$ because every marked pair was selected. For odd $N$, the still unused final label is either one or two more than $o_{m-1}$; in the latter case both labels are odd. It therefore labels the extra leaf at the right endpoint, since the selected sequence contains $m-1$. These assignments exhaust the interval bijectively and verify every edge. The expression for the central degree proves the bound.
\end{proof}

\begin{proposition}[Degree obstruction to small template covers]\label{prop:template-degree}
For any uniformly prime graph $G$ of order $N\ge2$ and maximum degree $\Delta$,
\[
 \tau(G)\ge
 1+\pi(\lceil(N-1)/2\rceil)-(N-1-\Delta).
\]
More precisely, if a template places a vertex of degree $d$ at offset $r\in\{0,\ldots,N-1\}$, its individual prime support omits at most $N-1-d$ primes up to $\max\{r,N-1-r\}$.
\end{proposition}
\begin{proof}
Choose a side of $r$ on which there are $L=\max\{r,N-1-r\}$ available positions. For every prime $p\le L$ missing from the support, the position at distance $p$ on that side cannot be occupied by a neighbor: this would give an edge of difference $p$. Distinct primes give distinct nonneighbors. There are exactly $N-1-d$ nonneighbors of the distinguished vertex. Apply the conclusion to a maximum-degree vertex in any template of a minimum cover. This template's support is contained in the global support of size at most $\tau(G)-1$ by Theorem~\ref{thm:template-support}, and $L\ge\lceil(N-1)/2\rceil$.
\end{proof}

\begin{corollary}[Near-linear lower bound for tree template complexity]\label{cor:tree-template-lower}
Let $T_{\rm tree}(N)$ be the maximum template complexity of a uniformly prime tree on $N$ vertices. Then
\[
 \boxed{\displaystyle T_{\rm tree}(N)\ge
 (\tfrac12-o(1))\frac{N}{\log N}.}
\]
This lower bound holds for the specific trees in Theorem~\ref{thm:upg-near-star}, for every sufficiently large order, not only along a subsequence.
\end{corollary}
\begin{proof}
Combine Theorem~\ref{thm:upg-near-star} and Proposition~\ref{prop:template-degree}, noting that $\sqrt N\log N=o(N/\log N)$. The prime number theorem gives $\pi(\lceil(N-1)/2\rceil)\sim N/(2\log N)$.
\end{proof}

\begin{lemma}[Rough labels with few relevant prime divisors and conflicts]\label{lem:few-relevant-primes}
Fix $0<\theta<1/2$ and $\kappa>0$. In any subinterval of length at least $\kappa N$ of an interval $I$ of $N$ consecutive positive integers, for sufficiently large $N$ there is an $N^\theta$-rough label $x$ with
\[
 \#\{p<N:p\mid x,\ p\text{ prime}\}=O_{\theta,\kappa}(\log\log N),\qquad
 \#\{z\in I\setminus\{x\}:\gcd(x,z)>1\}
 =O_{\theta,\kappa}\left(\frac{N^{1-\theta}}{\log N}\right).
\]
Both bounds hold for the same label, independently of the starting integer, and the first counts only primes small enough to divide another interval member.
\end{lemma}
\begin{proof}
Set $y=N^\theta$ and let $A$ be the $y$-rough candidates in the specified subinterval. Lemma~\ref{lem:interval-linear-sieve} with any fixed exponent gap smaller than $1/2-\theta$ gives $|A|\gg_{\theta,\kappa} N/\log N$; the fixed proportional loss in the subinterval length is harmless for large $N$. For any $y<p<N$, the multiples of $p$ in the whole interval have quotients forming a consecutive interval of length $M\le N/p+1$. If a multiple belongs to $A$, its quotient avoids every prime at most $y$. Choose the exponent $\delta$ in Lemma~\ref{lem:uniform-interval-sieve} smaller than $\theta$ and apply its upper bound to the primes up to $M^\delta\le y$ (for large $N$). By Mertens' theorem, with bounded $M$ included trivially, this gives
\[
 \#\{x\in A:p\mid x\}\ll_\theta\frac{N/p}{\log(2N/p)} .
\]
For each $h\ge0$ consider primes in $(N/2^{h+1},N/2^h]$ exceeding $y$. There are $O_\theta(N/(2^h\log N))$ of them by the prime number theorem, and each contributes $O(2^h/(h+1))$ incidences. Let $H=\lfloor\log_2(N/y)\rfloor$. The sum of the support sizes is therefore at most
\[
 O_\theta\left(\frac{N}{\log N}\sum_{h=0}^H\frac1{h+1}\right)
 =O_\theta\left(\frac{N\log\log N}{\log N}\right).
\]
For a candidate divisible by $p$, there are at most $N/p$ other interval members divisible by $p$: the number equals the sum of the two floors of the distances to the interval extremes divided by $p$. Any conflict belongs to at least one such prime class, and no prime $p\ge N$ causes a conflict. Weighting the incidence bound by $N/p$ consequently bounds the sum of the conflict counts by
\[
 O_\theta\left(\frac{N}{\log N}\sum_{h=0}^H\frac{2^h}{h+1}\right)
 =O_\theta\left(\frac{N^2}{y(\log N)^2}\right).
\]
Here $\sum_{h=0}^H2^h/(h+1)=O(2^H/(H+1))$, by splitting at $\lfloor H/2\rfloor$ and bounding the second part by a geometric series; $H+1\asymp_\theta\log N$. Divide both estimates by $|A|$. At most a third of the candidates exceed three times the corresponding upper bound on either average. Hence some candidate meets both bounds simultaneously.
\end{proof}

\begin{theorem}[Explicit near-star trees with economical template covers]\label{thm:tree-template-quasipoly}
For every sufficiently large $N$ there is a uniformly prime tree $U_N$ of order $N$ with
\[
 \Delta(U_N)\ge N-O(N^{3/4}\log N\log\log N),\qquad
 (\tfrac12-o(1))\frac{N}{\log N}\le\tau(U_N)
 \le \exp(O(\log N\log\log N)).
\]
All noncentral vertices have degree at most three.
\end{theorem}
\begin{proof}
Use the tree construction of Theorem~\ref{thm:upg-near-star}, now with $k=\lceil C N^{3/4}\log N\log\log N\rceil$. Choose the central label in the middle third of the paired block using Lemma~\ref{lem:few-relevant-primes} with $\theta=1/4$. It is odd and the set $S_x$ of its prime divisors below $N$ has size at most $K\log\log N$, all exceeding $N^{1/4}$. Each such prime divides at most $N/p$ other labels of the interval (up to an additive constant), so there are $O(N^{3/4}\log\log N)$ conflicting labels. The marked-index lemma and the labeling of Theorem~\ref{thm:upg-near-star} therefore apply, including the odd-order case.

Fix a deterministic rule for the binary steps and the subsequent step-splittings in Lemma~\ref{lem:marked-dyadic-completion}, and assign the extra central leaves in increasing label order using any fixed ordering of those vertices. The pair marks are determined by the starting parity, the offset of $x$, and $S_x$: another label at offset $t$ is noncoprime to $x$ exactly when some $p\in S_x$ divides $t-\operatorname{offset}(x)$. No prime at least $N$ can divide two distinct labels of $I$. Thus all templates produced by this deterministic labeling rule are among at most
\[
 2N\sum_{0\le j\le K\log\log N}\binom{\pi(N)}j
 \le \exp(O(\log N\log\log N))
\]
possibilities, regardless of the size of the starting integer. They cover all starts. The degree formula and Proposition~\ref{prop:template-degree} give the remaining claims as $N^{3/4}\log N\log\log N=o(N/\log N)$.
\end{proof}

In conjunction with the prime-cover maximum-degree obstruction (Theorem~\ref{thm:prime-cover-degree}), the first construction bounds the optimal degree deficit among order-$N$ uniformly prime trees between $\gg\log N\log\log\log N/\log\log N$ and $O(\sqrt N\log N)$. In particular its deficit tends to infinity, even though its relative deficit tends to zero.

The two tree constructions address different quantitative questions: the first gives the smaller degree deficit; the second gives a much smaller explicit upper bound on the number of templates for its own family. Neither asserts that all uniformly prime trees have economical covers. Theorem~\ref{thm:near-star-short-spiders} below simultaneously obtains a small diameter, nearly maximal degree, and economical covers in a spider family.

\begin{lemma}[Abundance of connected regular bipartite graphs]\label{lem:regular-bipartite-count}
For each fixed integer $d\ge3$ and even $n=2m$ tending to infinity, the number of isomorphism classes of connected simple $d$-regular bipartite graphs on $n$ vertices is at least
\[
 \exp\big((d/2-1)n\log n-O_d(n)\big).
\]
\end{lemma}
\begin{proof}
Take two fixed labeled parts of size $m$. Choose an ordered first perfect matching in $m!$ ways, and a second for which their union is a Hamiltonian cycle in $(m-1)!$ ways (the relative permutation must be a single cycle). Successively add $d-2$ further perfect matchings, each disjoint from every previous edge. To see that at least $m!\exp(-O_d(m))$ choices are available at each stage, suppose $j<d$ matchings have already been used. Choose allowed matches for the first $m-2d$ left vertices in a fixed order. When $r>2d$ right vertices remain, at least $r-j$ choices of partner are available. The remaining balanced bipartite graph on $2d+2d$ vertices has minimum degree at least $2d-j\ge d$, and hence has a perfect matching by Hall's theorem: a nonempty subset of at most $d$ left vertices has at least $d$ neighbors, while a larger subset must meet the neighborhood of every right vertex. Assign a completion to each partial matching. The number of partial choices is at least $\prod_{r=2d+1}^m(r-j)=(m-j)!/(2d-j)!$. For fixed $d$ this is at least $m!\exp(-O_d(m))$.

The union is simple, connected, bipartite, and $d$-regular. At each left vertex its $d$ incident edges can be assigned to the ordered matchings in at most $d!$ ways; hence any labeled graph occurs at most $(d!)^m$ times. An isomorphism class has at most $(2m)!$ labeled graphs. Dividing the product of the matching counts by these two factors and using Stirling's formula gives the bound.
\end{proof}

\begin{theorem}[Unbounded template complexity at fixed maximum degree]\label{thm:bounded-degree-template-lower}
For every fixed integer $d\ge3$ and every $\varepsilon>0$, for all sufficiently large $N$ there exists a connected bipartite uniformly prime graph $H_N$ of order $N$ with
\[
 \boxed{\displaystyle
 \Delta(H_N)\le d+1,\qquad
 \tau(H_N)\ge(\log N)^{d/2-\varepsilon}.}
\]
In particular, template complexity is unbounded even in the class of connected bipartite uniformly prime graphs of maximum degree four.
\end{theorem}
\begin{proof}
It suffices to prove the assertion for arbitrarily small $\varepsilon>0$. Fix constants $1<b<a<d/2$ with $b>d/2-\varepsilon$, set $s=\lfloor(\log N)^b\rfloor$, and take $y=(\log N)^a$. By the prime number theorem, the first $s$ primes are all at most $y$ for sufficiently large $N$. If $S$ is any set of at most $s$ primes, the number of positive integers at most $N$ supported on $S$ is at most $\Psi(N,y)$: order the primes of $S$ increasingly and replace each by the corresponding smallest prime in the unique factorization. This injection can only decrease the integers.

Choose a fixed $\sigma$ satisfying $1-1/a<\sigma<1-2/d$. Rankin's elementary estimate gives
\[
 \Psi(N,y)\le N^\sigma\prod_{p\le y}(1-p^{-\sigma})^{-1}
 \le N^\sigma\exp(O_\sigma(y^{1-\sigma}))
 =N^{\sigma+o(1)}.
\]
Here the logarithm of the product is bounded by a constant times $\sum_{2\le j\le y}j^{-\sigma}$, and $a(1-\sigma)<1$. Thus the graph on the $N$ offsets in which two distinct offsets are adjacent when their difference is supported on $S$ has at most $N^{1+\sigma+o(1)}$ edges, uniformly in $S$.

Use Corollary~\ref{cor:degenerate-linear} with $D=d$, taking its constant $C_d\ge2$ large enough also for the structural degree conclusion of Theorem~\ref{thm:degenerate-extension}. Choose $n$ to be the largest even integer at most $N/C_d$; then $n\asymp_d N$. We count isomorphism classes of $d$-regular connected bipartite graphs on $n$ vertices that can be embedded as subgraphs of at least one of the smooth-difference offset graphs just described. Only primes below $N$ matter. There are at most $(s+1)N^s$ choices of $S$, at most $2^N$ choices of occupied offsets, and for each such choice at most $\binom{M}{dn/2}$ choices of edges, where $M=\lceil N^{1+\sigma+o(1)}\rceil$ is a uniform edge upper bound. (Allowing edges outside the occupied offsets only enlarges the count.) Consequently the logarithm of this upper bound is at most
\[
 O(s\log N+N)+\frac{dn}{2}\log\left(\frac{eM}{dn/2}\right)
 \le (d\sigma/2+o(1))n\log N .
\]
By Lemma~\ref{lem:regular-bipartite-count}, the logarithm of the total number of isomorphism classes is at least $(d/2-1-o(1))n\log N$. Since $d\sigma/2<d/2-1$, some connected simple $d$-regular bipartite graph $F$ cannot be embedded into any of the offset graphs with at most $s$ supporting primes.

Extend $F$ to a uniformly prime graph $H_N$ of order $N$ by Corollary~\ref{cor:degenerate-linear}. The extension attaches trees at single vertices of $F$, preserving connectedness and bipartiteness, and has maximum degree at most $d+1$ by Theorem~\ref{thm:degenerate-extension}. If $\tau(H_N)\le s+1$, Theorem~\ref{thm:template-support} provides a cover whose global support contains at most $s$ primes. Restricting any one of its templates to the induced copy of $F$ embeds $F$ into the corresponding smooth-difference graph on $N$ offsets, contrary to the choice of $F$. Therefore $\tau(H_N)>s+1$, which proves the required inequality.
\end{proof}

In contrast to the degree obstruction for trees, the bounded-degree result is a counting argument, not a construction of an explicit regular core. It gives a polylogarithmic lower bound for fixed degree and shows that even very sparse uniformly prime graphs cannot in general be described using a uniformly bounded number of templates. The next subsection removes the degree increase in the bounded-degree argument and obtains a specific lower bound for subcubic trees.

\section{Parity-separated covers, degree-preserving extensions and subcubic graphs}\label{nav:sec:template-degree}

The previous bounded-degree result increased the maximum degree of the regular core by one. We remove this loss for bipartite graphs and obtain exponentially many examples of logarithmic girth. We also obtain an exact four-template family of subcubic trees, and sharpen the lower bound for the nearly maximal-degree trees.

\begin{theorem}[Parity-separated prime supports]\label{thm:parity-separated-support}
For a uniformly prime graph $G$ of order $N$, let $k_\epsilon(G)$ be the minimum number of offset templates covering all positive starts of parity $\epsilon\in\{0,1\}$. In an inclusion-minimal cover of that parity by $k$ templates, the union of their odd prime supports has size at most $k-1$.

If $G$ does not have a proper two-coloring whose class sizes differ by at most one, then
\[
 \boxed{\tau(G)=k_0(G)+k_1(G).}
\]
If in addition $N$ is even, then $k_0(G)=k_1(G)$, and in particular $\tau(G)$ is even.
\end{theorem}
\begin{proof}
Fix the starting parity. Every member of an inclusion-minimal cover is valid at some start of this parity, so its coordinate at prime two, if present, imposes no further restriction on starts of that parity. By the Chinese remainder theorem, after fixing the start modulo two, the coordinates at odd primes still range independently over their full residue sets. Applying precisely the Hall argument of Theorem~\ref{thm:template-support} to the odd coordinates therefore gives the bound $k-1$.

An offset template with no prime two in its support has only odd edge differences; the parity of its offsets gives a proper two-coloring with class sizes $\lfloor N/2\rfloor$ and $\lceil N/2\rceil$. Under the stated hypothesis every template has prime two in its support, and any template valid somewhere is valid on at most one starting parity (an even edge difference is forbidden when its endpoints are even). Hence a cover splits into covers of the two disjoint starting parities, and conversely the union of two such covers covers all starts. This proves the equality.

Finally reflection sends an offset $s(v)$ to $N-1-s(v)$. At a start $a$, the reflected labels are the negatives of the original labels at start $-a-N+1$. Although this latter start may be negative, the divisibility tests depend only on residues modulo primes below $N$, and we may add a sufficiently large even multiple of their product to make it positive without altering its parity or any test. For even $N$ the reflected start has opposite parity. Thus reflection transforms any cover of one parity into a cover of the other; applying it twice gives equality of their minimum sizes.
\end{proof}

\begin{corollary}[Improved tree-template lower bound]\label{cor:tree-template-parity-sharp}
If $G$ is uniformly prime, has order $N\ge2$, and admits no balanced proper two-coloring (class sizes differing by at most one), then
\[
 \tau(G)\ge 2\pi(\lceil(N-1)/2\rceil)-2(N-1-\Delta(G)).
\]
Consequently the trees $T_N$ and $U_N$ of Theorems~\ref{thm:upg-near-star} and~\ref{thm:tree-template-quasipoly} satisfy
\[
 \boxed{\displaystyle
 \tau(T_N),\ \tau(U_N)\ge(1-o(1))\frac{N}{\log N}.}
\]
In particular the coefficient in Corollary~\ref{cor:tree-template-lower} can be doubled.
\end{corollary}
\begin{proof}
In any template a maximum-degree vertex forces at least $\pi(\lceil(N-1)/2\rceil)-(N-1-\Delta(G))$ distinct supporting primes by Proposition~\ref{prop:template-degree}. At most one is two. The first conclusion of Theorem~\ref{thm:parity-separated-support} gives the lower bound $\pi(\lceil(N-1)/2\rceil)-(N-1-\Delta(G))$ on each parity-cover size; sum them using the second conclusion. Both tree families have degree exceeding $\lceil N/2\rceil$ for sufficiently large $N$, so cannot have a balanced proper two-coloring. Their degree deficits are $o(N/\log N)$, and the prime number theorem proves the asymptotic lower bound.
\end{proof}

\begin{theorem}[Linear template-complexity lower bound at nearly maximal degree]\label{thm:linear-tree-template-lower}
Suppose $G_N$ is a uniformly prime graph of order $N$ with maximum degree satisfying
\[
 N-1-\Delta(G_N)=o(N/\log N).
\]
Then, with $\gamma$ denoting Euler's constant,
\[
 \boxed{\displaystyle
 \tau(G_N)\ge (e^\gamma/2-o(1))N.}
\]
In particular this holds for both tree families in Theorems~\ref{thm:upg-near-star} and~\ref{thm:tree-template-quasipoly}, and hence $T_{\rm tree}(N)\ge(e^\gamma/2-o(1))N$.
\end{theorem}
\begin{proof}
Put $d=N-1-\Delta(G_N)$, and consider any offset template. Place a maximum-degree vertex at offset $r$ and take the longer side of $r$, of length $L=\max\{r,N-1-r\}\ge(N-1)/2$. Let $A$ be the set of primes at most $L$ absent from the support of this template. By Proposition~\ref{prop:template-degree}, $|A|\le d$. We first bound its reciprocal mass, improving on its cardinality restriction. Every $t\in[1,L]$ divisible by a prime in $A$ corresponds on the chosen side to a nonneighbor of the vertex. In particular the union of these sets of multiples has size at most $d$.

Write $R=\sum_{p\in A}1/p$ and $f(t)=\#\{p\in A:p\mid t\}$. Since $p\le L$, we have $\lfloor L/p\rfloor\ge L/(2p)$; the count of common multiples of distinct $p,q$ is at most $L/(pq)$. Therefore
\[
 \sum_{t=1}^L f(t)\ge \frac{L R}{2},\qquad
 \sum_{t=1}^L f(t)^2\le L(R+R^2).
\]
The Cauchy--Schwarz inequality on the support of $f$ gives
\[
 d\ge\frac{L R}{4(1+R)}
\]
when $R>0$. It follows that $R\le4d/(L-4d)=o(1)$ uniformly in the template for large $N$; the same is immediate when $R=0$.

Let $y=N/(\log N)^2$, which is less than $L$ for large $N$. Take any finite cover by $k$ templates, and choose independently and uniformly the start residues modulo all primes $p\le y$. A template survives these choices if no chosen coordinate invalidates it. At every supporting prime there is at least one forbidden residue. If $S$ is the support of the template, its survival probability is at most
\[
 \prod_{\substack{p\le y\\p\in S}}(1-1/p)
 \le \prod_{p\le y}(1-1/p)\exp(2R)
 =\frac{e^{-\gamma}+o(1)}{\log N}.
\]
Here we used $-\log(1-1/p)\le2/p$, the reciprocal-mass bound just proved, Mertens' theorem, and $\log y\sim\log N$. The error is uniform in the templates and does not depend on $k$.

There is a choice of small-prime residues leaving at most $(e^{-\gamma}+o(1))k/\log N$ surviving templates by the expectation bound. Every surviving template has at least
\[
 m_N=\pi(\lceil(N-1)/2\rceil)-d-\pi(y)
      =(\tfrac12-o(1))\frac{N}{\log N}
\]
supporting primes above $y$, by Proposition~\ref{prop:template-degree} and the prime number theorem. If there were at most $m_N$ surviving templates, we could assign a different supporting prime above $y$ to each of them greedily, and choose a forbidden start residue at each assigned prime. This would invalidate all remaining templates without disturbing the small-prime choices. By the Chinese remainder theorem a positive start realizes all these residues, contradicting the covering property. Thus the upper bound on the number of survivors must exceed $m_N$, which rearranges to $k\ge(e^\gamma/2-o(1))N$. In particular it holds for a minimum cover. Both near-star constructions have $d=o(N/\log N)$, verifying the final claim.
\end{proof}

\begin{theorem}[High-degree spiders with two leg lengths]\label{thm:near-star-short-spiders}
Fix $0<\theta<1/2$. There is a constant $C_\theta$ such that, for every sufficiently large $N$ and every pair of integers $L,r$ satisfying
\[
 C_\theta\log\log N\le L\le N^\theta,\qquad
 \frac{C_\theta N^{1-\theta}}{\log N}\le r\le
 \left\lfloor\frac{N-1}{L}\right\rfloor-1,
\]
the spider with $r$ legs of length $L$ and $m=N-1-rL$ unit legs is uniformly prime. It has maximum degree $N-1-r(L-1)$, diameter $2L$, and
\[
 \log\tau\le O_\theta(\log N\log\log N+L).
\]
In particular, for every fixed $\varepsilon>0$ and all sufficiently large $N$ there are uniformly prime spiders $T_N$ with just two leg lengths such that
\[
 \begin{gathered}
 \Delta(T_N)\ge N-O_\varepsilon(N^{1/2+\varepsilon}),\qquad
 \operatorname{diam}(T_N)=O_\varepsilon(\log\log N),\\
 (e^\gamma/2-o(1))N\le\tau(T_N)
 \le\exp(O_\varepsilon(\log N\log\log N)).
 \end{gathered}
\]
All their noncentral vertices have degree at most two.
\end{theorem}
\begin{proof}
Take an arbitrary positive interval $I$ of length $N$. By Lemma~\ref{lem:few-relevant-primes} with cutoff $y=N^\theta$, select an odd $y$-rough label $x$ in the middle third such that its set $P_x$ of prime divisors less than $N$ has size at most $K_\theta\log\log N$ and the number of labels other than $x$ not coprime to it is at most $K_\theta N^{1-\theta}/\log N$. Call these latter labels marked. For two distinct labels of $I$, any common prime divisor is less than $N$. In particular a label is marked precisely when its difference from $x$ is a nonzero multiple of some prime in $P_x$.

Partition the run on each side of $x$ into blocks of $L$ consecutive labels, beginning at the outside end and leaving a remainder of fewer than $L$ labels next to $x$. Both remainders are entirely unmarked, since every label there has nonzero distance less than $L\le y$ from $x$. The number of complete blocks is at least $\lfloor(N-1)/L\rfloor-1$, regardless of the offset of $x$. Each block contains at most $|P_x|$ marked labels: for each $p\in P_x$ at most one member of a block of length $L\le y<p$ is divisible by $p$. The number of blocks meeting the marked set is at most the total number of marked labels.

We show that every complete block $J=[b,c]$ has a coprime Hamiltonian path rooted at a label coprime to $x$. Put $k=2\lfloor L/32\rfloor$. For large $N$ the lower bound on $L$ guarantees $k\ge8$, $Q_k>L-1$ (by the primorial estimate in~\eqref{eq:tadpole-primorial}), and $2k\le L/8$. The number of even labels $u$ in $J$ satisfying $u-b,c-u\ge2k$ is at least $\lfloor(L-4k)/2\rfloor$. On increasing $C_\theta$ this exceeds $K_\theta\log\log N$ uniformly over the entire permitted range of $L$. So one such even label is unmarked. Theorem~\ref{thm:central-even-path} supplies a Hamiltonian path of $J$ starting at this label, with no assumption on the starting parity of $J$ or its extreme labels. Using an even label at this root is compatible with the odd center $x$.

There are at most $r$ blocks containing marks, and at least $r$ complete blocks in total by the two bounds on $r$. Select exactly $r$ complete blocks, including every marked one. Assign the Hamiltonian path of each selected block to one long leg in order outwards from the hub, with its selected unmarked root joined to $x$. Assign all remaining labels to the unit legs; they are unmarked. These assignments partition $I$, all edges are coprime, and the graph itself depends only on $N,L,r$ and not on $I$. The degree formula follows by counting the $m+r$ legs; there are at least two long legs for large $N$ because of the lower bound on $r$. This also gives diameter $2L$.

For the template bound, choose every ambiguity by a fixed deterministic rule: the first suitable hub offset, the first allowed even root in each selected block, a fixed ordering of blocks with marked ones included, the lexicographically first valid path of a block with that root, and increasing order of the unused offsets for the unit legs. For any chosen hub, the block partitions and marks are determined by its offset and $P_x$. The starting parity and all internal coprimality decisions in the selected blocks are determined by the residue of the initial integer modulo $R_L=\prod_{p\le L}p$, since intra-block differences are at most $L-1$. The choice of unmarked root depends additionally only on the already determined mark set. Thus the number of distinct offset templates is at most
\[
 N R_L\sum_{j\le K_\theta\log\log N}\binom{\pi(N)}{j}
 \le\exp\big(O_\theta(\log N\log\log N+L)\big),
\]
using $\log R_L=O(L)$. Every interval yields one of these templates, so they form a cover.

Finally take $L=\lceil C_\theta\log\log N\rceil$, and $r=\lceil C_\theta N^{1-\theta}/\log N\rceil$ (increase the constant if needed). Then $rL=o(N/\log N)$ and the upper bound on $r$ holds for all sufficiently large $N$. The degree deficit is $O_\theta(N^{1-\theta}\log\log N/\log N)$. For any fixed $\varepsilon>0$ choose $0<\theta<1/2$ with $1-\theta<1/2+\varepsilon$. This gives the desired degree bound; Theorem~\ref{thm:linear-tree-template-lower} applies to these same spiders and proves the linear template lower bound. The other assertions follow from the general construction.
\end{proof}

The construction gives an interval of admissible subdivision multiplicities for each allowed long-leg length, not a census at finitely many orders. It exploits the central-even endpoint theorem (derived from the interval Hamiltonicity results of Bani Mostafa and Ghorbani~\cite{BaniMostafaGhorbani2021}) on blocks whose marked sets are controlled by the number of relevant prime divisors. In contrast with the backbone construction of Theorem~\ref{thm:upg-near-star}, the hub is the only branching vertex and the diameter grows at most doubly logarithmically in the displayed specialization. The proof does not establish the corresponding asymptotic conclusion for spiders of diameter four (all long legs of length two), or determine the optimal fixed-diameter degree deficit.

\begin{theorem}[An exact four-template family of subcubic trees]\label{thm:subcubic-exact-four}
For every integer $N\ge16$ there exists a uniformly prime tree of order $N$ and maximum degree three having template complexity exactly four.
\end{theorem}
\begin{proof}
Let $F$ be the sixteen-vertex tree with vertices $0,\ldots,15$. Its edges comprise $0i$ for $i=1,2,3$, and, for $j=0,\ldots,5$, the two edges
\[
 (1+\lfloor j/2\rfloor)(4+2j),\qquad (4+2j)(5+2j),
\]
where each juxtaposition denotes the indicated pair of vertices. In other words, the degree-three core is a claw, each outer vertex of which supports two pendant paths of length two. Let $F_s$ result from adjoining a path of length $s=N-16$ at vertex $4$ (no addition for $s=0$). The maximum degree is three.

Here are four offset templates for $F$, in the vertex order $0,\ldots,15$. The first column gives the positive starting residues modulo six on which the row works, with residue zero written as six.
\begin{center}
\small
\begin{tabular}{c@{\qquad}l}
\toprule
Starts & Offset vector\\
\midrule
$2,4$ & $15,3,6,12,0,9,1,2,5,4,7,8,11,10,13,14$\\
$2,6$ & $5,2,8,11,1,0,3,4,7,6,9,10,12,13,14,15$\\
$1,3$ & $4,1,7,13,0,8,2,3,6,5,10,9,12,11,14,15$\\
$1,5$ & $6,2,9,15,0,1,4,5,8,7,10,11,12,3,14,13$\\
\bottomrule
\end{tabular}
\end{center}
Every row is a permutation of $0,\ldots,15$. Direct subtraction on the fifteen specified edges shows that the differences have no prime factors outside $\{2,3\}$, and that neither of these primes divides both labels for any of the listed starts. The residue table therefore certifies all positive starts. To label $F_s$ on an interval starting at $a$, use a row on the final sixteen labels, with start $b=a+s$, and put $b-1,b-2,\ldots,a$ on the attached path in order away from vertex $4$. Vertex $4$ has offset zero in three rows, and offset one in the second row, which is used only for even $b$. The joining edge thus has difference one, or difference two between two odd labels. All path edges are consecutive. These are four fixed offset templates for each $s$ and cover every start.

For the lower bound the two class sizes of the connected bipartite graph $F$ are seven (including vertex $4$) and nine. The attached path contributes $\lfloor s/2\rfloor$ to the smaller class and $\lceil s/2\rceil$ to the larger, so their sizes differ by two or three. Hence Theorem~\ref{thm:parity-separated-support} applies. In a template valid for every start of one parity, even labels must form an independent set of vertices of degree at most two, by Lemma~\ref{lem:parity-difference}. In $F$, the induced subgraph on degree-at-most-two vertices is six disjoint edges. For $s\ge1$, vertex $4$ becomes degree three, replacing one of those edges by a singleton, and the new vertices form a separate path of order $s$ in this induced subgraph. Thus the maximum such independent set has size $6+\lceil s/2\rceil$, also valid at $s=0$. This is strictly smaller than $\lfloor(16+s)/2\rfloor=8+\lfloor s/2\rfloor$, the minimum possible number of even labels. No single template can cover either parity in full. Therefore $k_0(F_s),k_1(F_s)\ge2$, and their sum is at least four. The four-row construction proves equality.
\end{proof}

\begin{theorem}[Degree-preserving extensions of matched bipartite graphs]\label{thm:matched-extension}
Fix an integer $D\ge3$. Let $F$ be a connected bipartite graph of order $n$ with maximum degree at most $D$, having a perfect matching and a prescribed vertex $v$ of degree less than $D$. For a constant $C_D$ and every $N\ge C_D n$, there is a connected uniformly prime induced extension of order $N$ and maximum degree at most $D$, obtained by attaching a single tree at $v$ and preserving every cycle of $F$.
\end{theorem}
\begin{proof}
For even $N$, divide any interval of length $N$ into two even-sized blocks, the first of length $2\lfloor N/4\rfloor$ and the second containing the remaining labels. Partition each into consecutive odd--even pairs; throughout both blocks the even partner of the odd label is either always one above or always one below it. Write $\mathcal M$ for the first (main) block. We select $n/2$ nonconsecutive pairs of $\mathcal M$, one per matching edge. First and last pairs are reserved.

For a fixed cutoff $P\ge3$ let the candidate pairs of $\mathcal M$ be those not reserved in which the odd member is $1\bmod4$ and neither member has an odd prime divisor at most $P$. The Chinese remainder theorem gives density $(1/4)\prod_{3\le p\le P}(1-2/p)$ for the odd members; here at each odd prime the two consecutive labels forbid two distinct residues. Thus for sufficiently large $N$, uniformly in the start, the number of candidates is at least $\eta_P N$, with
\[
 \eta_P=\frac1{16}\prod_{3\le p\le P}(1-2/p)\asymp(\log P)^{-2}.
\]
The last comparison follows from Mertens' theorem, since the product of $(1-2/p)/(1-1/p)^2=1-1/(p-1)^2$ over odd primes converges to a positive number.

For a candidate pair define its cost as the number of ordered pairs $(x,t)$ with $x$ one of its two labels, $t$ a label of the full interval outside that pair, and with a common odd prime divisor exceeding $P$. All such primes are below $N$. The candidate pairs are disjoint, so the sum of costs is at most
\[
 \sum_{P<p<N}(N/p+1)^2\le 4N^2\sum_{j>P}j^{-2}
 \le 4N^2/P,
\]
taking $P$ an integer. Fix $P$ sufficiently large in terms of $D$ that $32D/(P\eta_P)<\eta_P/2$. At least $\eta_P N/2$ pairs have cost at most $\eta_P N/(8D)$, by the sum bound. Call these pairs good.

Contract each matching edge for purposes of selecting pairs. The resulting adjacency graph between distinct matching edges has maximum degree at most $2(D-1)$, since each endpoint of a matching edge has at most $D-1$ other neighbors. Greedily assign a good pair to each matching edge, distinct from earlier assignments. Avoid pairs sharing an odd prime divisor between any label of the pair and a label of a pair assigned to an earlier adjacent matching edge. No small odd prime can cause such a conflict, and each earlier adjacent pair excludes at most its cost many pairs. Thus these adjacency exclusions total less than $\eta_P N/4$. The used pairs exclude at most $n/2$, which is at most $\eta_P N/8$ by taking $C_D\ge4/\eta_P$. There is always a good pair available. Increase $C_D$ if needed for the uniform candidate estimate to hold.

On the vertices of the bipartition class containing $v$ use the odd members of the assigned pairs, and on the other class their respective even partners. Each matching edge is consecutive; each other edge joins different selected pairs and hence has no common odd prime by construction, and cannot have a common factor two. This gives a coprime injection of $F$. The label $x$ of $v$ is odd. Its assigned pair is good, so $x$ has at most $\eta_P N/(8D)$ conflicts among the labels in the second block, because all common primes there are odd and exceed $P$. Choose an odd label $z$ in that block coprime to $x$, other than the smallest odd label. Such a label exists since the second block contains at least $N/4$ odd labels.

The removed main-block pairs are nonconsecutive, by their common odd residue modulo four. Consequently the odd members of the remaining main-block pairs in increasing order have differences two or four; the first and last pairs remain. Append the odd members of the second block in the order supplied by Lemma~\ref{lem:flexible-endpoint}, beginning with its smallest odd label and ending at $z$. The transition between the blocks has difference two, and all subsequent differences are two or four. These odd labels are assigned to the fixed backbone path on $(N-n)/2$ vertices, with each even partner on its pendant leaf. Join its final backbone vertex to $v$ by the coprime edge $zx$. Every label is used and every edge verified. The graph consists of $F$ and this single attached path corona, with a joining edge at its endpoint, and is independent of the starting integer. Its maximum degree is at most $D$, since $v$ has room for one new neighbor and the path corona has maximum degree at most three even after attachment. For odd $N$, use the even-order construction on the last $N-1$ labels, with the constant enlarged for the threshold, and attach one more leaf to the first backbone vertex. Its label is the smallest odd label of the even interval, so the remaining first integer joins it by a difference of one or a difference of two between odd labels. That backbone vertex has degree two before this padding (the backbone has at least two vertices); hence the degree bound persists. Only a single tree is attached to $F$, and all its edges and the attaching edge are bridges.
\end{proof}

\begin{corollary}[Degree-preserving linear-order bipartite extensions]\label{cor:degree-preserving-extension}
For fixed $D\ge3$, every connected bipartite graph $G$ of order $n$ and maximum degree at most $D$ having at least one vertex of degree less than $D$ has a connected uniformly prime induced extension of every order $N\ge C'_D n$ with maximum degree at most $D$ and with no new cycles. In particular every subcubic tree has a uniformly prime subcubic tree extension of linear order, and the construction is available at every sufficiently large order.
\end{corollary}
\begin{proof}
There is a matching of $G$ saturating all its degree-$D$ vertices. Indeed, make the two sides of the bipartition equally large by adding isolated vertices and fill all degree deficits using edges between the sides, allowing parallel edges until a $D$-regular bipartite multigraph is obtained. The total deficit is the same on both sides. Hall's theorem gives a perfect matching of this multigraph by counting incident edges from any left subset. Restrict its matching to the original edges of $G$; an original vertex of degree $D$ received no added edges and remains matched. Attach one new leaf to each unmatched original vertex. The resulting connected bipartite graph has a perfect matching, order at most $2n$, and maximum degree at most $D$. If any leaves were added, one of them is a vertex of degree less than $D$; otherwise the assumed spare vertex of $G$ serves this purpose. Apply Theorem~\ref{thm:matched-extension} to this graph at the chosen vertex. Added edges are all tree attachments, so the original copy is induced and no new cycles arise. In a tree a leaf provides the required spare degree (also for the singleton), and connectedness with absence of cycles ensures a tree extension.
\end{proof}

\subsection{Degree-preserving extensions without a bipartiteness assumption}

The matching hypothesis in the preceding construction can be removed without sacrificing the maximum degree. The following block construction deliberately extracts only odd labels from the main interval, and accounts for their unused even partners without attaching anything at the corresponding original vertices.

\begin{lemma}[An eight-label extraction block]\label{lem:eight-extraction}
In a block of eight consecutive positive integers, extract the first integer if it is odd, and the last integer otherwise. The remaining seven labels can label a fixed tree obtained from a three-edge star by subdividing each edge once, with the three original leaves receiving even labels. The three subdivision vertices receive the remaining odd labels, in their natural order. The two extreme odd labels are available as ports of degree two; the leaf at the port closest to the extracted label differs from that label by one.
\end{lemma}
\begin{proof}
For a block starting with an odd integer $o$, extract $o$. Its remaining odd labels are $o+2,o+4,o+6$. Choose as the center either $o+3$ or $o+5$, whichever is not divisible by three (at least one is not). Of its three edges to the odd labels, two have difference one and the other difference three with center coprime to three. If the center is $o+3$, give the three leaves labels $o+1,o+5,o+7$ respectively; if it is $o+5$, give them $o+1,o+3,o+7$. All leaf edges have difference one and the claimed port property holds.

For a block starting with an even integer and ending with the odd integer $o$, instead extract $o$ and reflect the construction in the order of the labels: the odd ports are $o-2,o-6$ and the middle odd label is $o-4$. Choose the center from $o-3,o-5$ according to divisibility by three, and use respectively the reflected leaf assignments. This is the same verification of absolute differences and coprimality, applied to the actual reflected labels (not an assumption that reflection preserves gcd). The three arms of this tree are structurally interchangeable.
\end{proof}

\begin{theorem}[Degree-preserving linear extensions of arbitrary bounded-degree graphs]\label{thm:degree-preserving-general}
For each integer $D\ge3$ there exists $C_D$ such that the following holds. Let $G$ be a connected simple graph of order $n\ge1$, maximum degree at most $D$, and let $v$ be any prescribed vertex with $\deg_G(v)<D$. For every integer $N\ge C_D n$ there is a connected uniformly prime graph $H$ of order $N$ containing $G$ as an induced subgraph, with
\[
 \Delta(H)\le D,\qquad
 \deg_H(u)=\deg_G(u)\quad(u\in V(G)\setminus\{v\}),\qquad
 \deg_H(v)=\deg_G(v)+1 .
\]
All the new vertices form a single tree attached to $v$ by one edge. In particular every cycle of $H$ is already a cycle of $G$. Neither bipartiteness nor a matching condition on $G$ is necessary.
\end{theorem}
\begin{proof}
Fix $N\ge C_D n$ with the constant to be determined. Put $m=\lfloor N/16\rfloor$, $M=8m$, and partition an arbitrary interval $[a,a+N-1]$ into a main block of length $M$ followed by the reservoir of length $N-M$. Split the main block into $m$ successive eight-label blocks, indexed from zero. Apply Lemma~\ref{lem:eight-extraction} in every block. The extracted labels are all odd, form an arithmetic progression of step eight, and use the same endpoint in every block for a fixed starting parity.

\emph{Choice of extracted labels for the original graph.}
Reserve the first and last extracted labels, and allow candidates only at even-numbered block indices different from these reserved indices. Thus no two candidates occur in consecutive blocks. Let $P\ge3$ be a fixed integer cutoff. Among allowed candidates retain those with no odd prime divisor at most $P$. Because the extracted progression on these indices has step sixteen, invertible modulo every odd prime, CRT and counting full periods give at least
\[
 \eta_P N,\qquad
 \eta_P=\frac1{64}\prod_{3\le p\le P}\left(1-\frac1p\right),
\]
such candidates for all sufficiently large $N$, uniformly in the start. The factor $1/64$ leaves a fixed margin below the asymptotic density $1/32$ before the sieve. Mertens' product theorem gives $\eta_P\asymp1/\log P$.

Define the cost of a retained label $x$ to count other labels in the full interval with which it shares an odd prime greater than $P$. Since a common divisor of distinct labels divides their difference, every such prime is below $N$. Counting ordered pairs via these primes bounds the sum of costs by
\[
 \sum_{P<p<N}(N/p+1)^2\le 4N^2\sum_{j>P}j^{-2}\le4N^2/P.
\]
Choose $P$ sufficiently large in terms of $D$ that $32D/(P\eta_P^2)<1$. At least $\eta_P N/2$ retained labels have cost at most $\eta_P N/(4D)$; call them good. Greedily assign distinct good labels to the $n$ vertices of $G$. At any step the at most $D$ earlier neighbors exclude at most $\eta_P N/4$ other labels in total: a conflict cannot be caused by two or by an odd prime at most $P$, and larger-prime conflicts are counted by the costs. The used labels exclude at most $n\le\eta_P N/8$ by increasing $C_D$. Thus the assignment is possible for every start. Let $x$ be the good odd label assigned to $v$.

\emph{A fixed auxiliary tree from the main block.}
In each eight-label block use the seven-vertex tree of Lemma~\ref{lem:eight-extraction}. Join them in their block order by an edge between one port of each successive pair of trees. Except in the first block, take the incoming port to be the smaller extreme odd label and the outgoing port to be the larger. Consecutive such ports across blocks differ by four. In block zero take the outgoing port to be the one nearest that block's extracted label. If the interval starts odd, this is the smaller port, and its edge to the smaller port of block one has difference eight. If the interval starts even, it is the larger port, and this edge has difference four. These differences are powers of two between odd labels. The resulting gadget chain is the same abstract tree for each starting parity, because the three subdivided arms of every gadget are interchangeable.

The $m-n$ extracted labels not assigned to $G$ form a second path in increasing order. Its successive differences are eight or sixteen, since no two assigned labels came from consecutive blocks. The first and last extracted labels have been reserved. Join the first remaining extracted label to the even leaf attached to the outgoing port of the first gadget. This edge has difference one by Lemma~\ref{lem:eight-extraction}. The root path has fixed order $m-n$ (positive for our choice of $C_D$), and the special leaf is determined by the outgoing port in the abstract gadget chain, regardless of the starting parity. All existing gadget-chain connections use distinct ports within each interior gadget; even leaves have degree one except for the special leaf, which now has degree two. This connected tree uses every main-block label not assigned to $G$, and its maximum degree is at most three.

\emph{Reservoir and parity cases.}
Write the reservoir length as $2t$ or $2t+1$. Its size is at least $N/2$, and each parity occurs at least $N/4-1$ times. Its smallest odd label is at difference two from the larger port of the final gadget when the main block starts odd, and difference four when it starts even. Connect the final gadget's outgoing port to this smallest odd label, which will label the first backbone vertex of the reservoir tree. Since $x$ is good and odd, at most $\eta_P N/(4D)$ of all labels other than $x$ in the interval are not coprime to it. In particular a reservoir endpoint label $z$ may be chosen coprime to $x$ of either desired parity, avoiding any fixed number of positions at the beginning of the reservoir. Increase $C_D$ to ensure $m\ge2$, $m-n\ge1$, and $t\ge3$.

For even reservoir length $2t$, partition it into consecutive pairs (each has one odd and one even). Form a backbone path of $t$ odd labels starting at its smallest odd label and ending at a different odd label $z$ coprime to $x$. Use Lemma~\ref{lem:flexible-endpoint} on the odd progression to take every successive difference two or four. Attach the even partner of each backbone label as its leaf. This is the fixed corona of a path.

For odd reservoir length $2t+1$ use instead a backbone of $t+1$ vertices with exactly one leaf at each of its first $t$ vertices and no leaf at its last vertex. When the reservoir starts odd, select an odd $z$ other than its first odd label, coprime to $x$. Leave $z$ unpaired; give each odd label below $z$ its consecutive even successor as partner, and each odd label above $z$ its consecutive even predecessor. These pairs use all the even labels exactly once. Traverse all $t+1$ odd labels from the smallest to $z$ by Lemma~\ref{lem:flexible-endpoint}, and attach their partners as leaves except at $z$.

When the odd-length reservoir starts even, choose an even $z$ coprime to $x$, excluding its first two even labels. The odd labels below $z$ take their consecutive even predecessors as partners, and those above $z$ take their consecutive even successors as partners. Every even label except $z$ is used once. Traverse the $t$ odd labels from the smallest to $z-1$ by Lemma~\ref{lem:flexible-endpoint}; these endpoints are distinct because of the two excluded even labels. Attach their respective even partners as leaves, and append $z$ to the backbone (difference one), without a leaf there. This gives precisely the same abstract reservoir tree as in the preceding odd-length case. All backbone and leaf edges are coprime in every case.

Finally connect the terminal backbone vertex (label $z$) to $v$ (label $x$). This edge is coprime by choice. All labels have now been used once. The auxiliary gadget chain, attached root path and reservoir tree form a fixed single tree: its sizes are functions of $N,n$ alone, and neither the selected block indices nor the interval start affect its abstract structure. Their degrees are at most three, including the final joined backbone vertex (which has degree at most three after attaching $v$). The original graph remains induced, and the only newly incident edge at an original vertex is the prescribed edge at $v$. Thus all the structural conclusions hold and $H$ is uniformly prime.
\end{proof}

\begin{corollary}[Exact minimum degree budget for arbitrarily large connected hosts]\label{cor:degree-host-exact}
For a connected graph $G$, define $d_\infty(G)$ as the least integer $D$ such that $G$ has connected uniformly prime induced hosts of maximum degree at most $D$ at every sufficiently large order. Then
\[
 \boxed{\displaystyle d_\infty(G)=
 \max\{2,\Delta(G)+\mathbf1_{\{G\text{ is regular}\}}\}.}
\]
The same formula holds if only arbitrarily large host orders are required. For $\Delta(G)\ge3$, a nonregular connected graph has a degree-preserving host at every sufficiently large order, with all new vertices in one tree attached at any prescribed vertex of degree less than $\Delta(G)$. For regular graphs of degree at least two, the degree overhead of one is both necessary and sufficient.
\end{corollary}
\begin{proof}
Every induced host has maximum degree at least $\Delta(G)$. A connected graph of maximum degree at most one has order at most two, so the asymptotic budget is at least two. If $G$ is regular of degree $\Delta(G)$, a proper connected induced extension must add an edge incident with some original vertex, increasing that vertex's degree. Hence the right side is a lower bound even if only arbitrarily large orders are required.

For a nonregular $G$ of maximum degree at least three, apply Theorem~\ref{thm:degree-preserving-general} with $D=\Delta(G)$ at any vertex of smaller degree. For a regular $G$ of degree at least two apply it with $D=\Delta(G)+1$ at any original vertex. It gives the right-side bound at every sufficiently large integer order, and the one-tree assertion as well. A connected nonregular graph of maximum degree two is a path; the connected graphs of degree at most one are a singleton and an edge. Each occurs as an induced subgraph of every sufficiently long path, which is uniformly prime by consecutive labeling. This handles every remaining case.
\end{proof}

The degree obstruction is purely graph-theoretic in the regular case, whereas sufficiency for general nonbipartite graphs uses the odd-label extraction rather than saturating a matching. In particular, for each fixed $D\ge3$, having a vertex of degree less than $D$ is the exact condition for a connected graph of maximum degree at most $D$ to admit properly larger connected uniformly prime induced hosts of that degree budget. Indeed the regular case has no connected proper induced host at that budget and is itself not uniformly prime by Theorem~\ref{uni:thm:degree}.

\begin{theorem}[Simultaneous induced universality at bounded host degree]\label{thm:degree-bounded-simultaneous}
Fix integers $d\ge3$ and $B\ge d$. Write $\mathcal F_d(n)$ for all finite simple graphs of order at most $n$ and maximum degree at most $d$, and $\mathcal F_d^0(n)$ for those having no $d$-regular connected component. Let $U_{d,B}(n)$ and $U^0_{d,B}(n)$ denote the minimum orders of connected uniformly prime graphs of maximum degree at most $B$ containing every member of the respective families as an induced subgraph, with value $\infty$ if no such host exists. For fixed $d,B$ and $n\to\infty$,
\[
 \boxed{\displaystyle
 \log U^0_{d,B}(n)=(d/2-1)n\log n+O_{d,B}(n)\qquad(B\ge d).}
\]
If $B\ge d+1$, then
\[
 \boxed{\displaystyle
 \log U_{d,B}(n)=(d/2-1)n\log n+O_{d,B}(n).}
\]
If $B=d$, the latter host does not exist for $n\ge d+1$. The two asymptotic formulas are unchanged if the target families are restricted to connected graphs, or if both the target families and the hosts are restricted to bipartite graphs (for the bipartite impossibility at $B=d$, take $n\ge 2d$). Moreover, the upper bounds give hosts at \emph{every} integer order above a sufficient threshold of the form $\exp((d/2-1)n\log n+O_d(n))$.
\end{theorem}
\begin{proof}
\emph{Counting the connected types.} Let $a_d(m)$ be the number of isomorphism classes of connected graphs of order $m$ and maximum degree at most $d$. There are at most
\[
 \sum_{j=0}^{\lfloor dm/2\rfloor}\binom{\binom m2}{j}
 \le \exp((d/2)m\log m+O_d(m))
\]
labeled graphs of maximum degree at most $d$. Here and below, finitely many small $m$ may be absorbed into the constants. The automorphism group of a connected graph of maximum degree at most $d$ has order at most $m d^{m-1}$: fix a rooted spanning tree, determine the image of the root, and for each vertex in parent-before-child order choose the image among the at most $d$ neighbors of its parent's image. Thus each connected type has at least $m!/(m d^{m-1})$ labelings. Stirling's formula gives
\[
 a_d(m)\le\exp((d/2-1)m\log m+O_d(m)).
\]
In particular $\sum_{m\le n} a_d(m)\le\exp((d/2-1)n\log n+O_d(n))$.

For the reverse bound let $m=2\lfloor n/2\rfloor$. Lemma~\ref{lem:regular-bipartite-count} provides at least $\exp((d/2-1)m\log m-O_d(m))$ connected $d$-regular bipartite types of order $m$. From each delete one edge on a cycle; the result is connected, bipartite and not $d$-regular. For a fixed resulting isomorphism type, every possible original type is obtained by adding a single edge to a labeled representative, so the loss in the number of types is at most $\binom m2$. Consequently even the connected bipartite members of $\mathcal F_d^0(n)$ of order $m$ number at least
\[
 \exp((d/2-1)n\log n-O_d(n)).
\]
This also justifies the parity change from $m$ to $n$.

\emph{Lower bound for any bounded-degree host.} In a graph of order $N$ and maximum degree at most $B$, every connected $m$-vertex subset can be encoded by a root vertex, an ordered rooted spanning tree shape, and the choice of a neighbor of each embedded parent for each of its children. Order the vertices and the neighbor lists of the host arbitrarily to make the encoding unambiguous. There are at most $4^{m-1}$ ordered rooted tree shapes (encode their depth-first traversal by a balanced word of length $2m-2$), and at most $B^{m-1}$ choices of neighbors. Thus there are at most $N(4B)^{m-1}$ connected $m$-vertex subsets. Each such subset induces only one graph type. Comparing with the preceding lower count proves
\[
 \log N\ge(d/2-1)n\log n-O_d(n)-(m-1)\log(4B).
\]
For fixed $B$ this is the asserted lower bound, independent of uniform primality and valid even for universality over the connected bipartite subfamily.

\emph{Upper bound with all target components induced.} Take $n$ disjoint copies of a representative of every connected isomorphism type of order at most $n$ and maximum degree at most $d$; for $\mathcal F_d^0(n)$ include only the types not $d$-regular. Let $t$ be the number of copies. Form a new backbone path on $t$ vertices, and join its $i$th vertex by a single edge to a vertex of the $i$th copy. In the restricted family choose a vertex of degree less than $d$, which exists in each copy. In the unrestricted family any vertex suffices if the degree budget is $d+1$. The resulting connected core $K$ has maximum degree at most $d$ or $d+1$, respectively, since its backbone has degree at most three. An endpoint of the backbone has degree at most two and therefore a spare degree for either budget. Its order satisfies
\[
 |V(K)|\le(n+1)t\le\exp((d/2-1)n\log n+O_d(n)).
\]
Every target graph embeds inducedly: use a distinct copy for each component (there are at most $n$ components), selecting no backbone vertices. No edges join the selected copies directly. For the bipartite versions take only bipartite representatives; attaching them by single bridge edges to a path makes $K$ bipartite. Apply Theorem~\ref{thm:degree-preserving-general} at the spare backbone endpoint, with $D=d$ or $D=d+1$. The resulting host has the required budget at every order $N\ge C_D |V(K)|$, preserves all the induced subgraphs of $K$, and is bipartite whenever $K$ is, since the extra attachment is a tree.

Finally, if a connected induced host of maximum degree at most $d$ contains a $d$-regular connected graph $F$, all vertices of that copy have exhausted their degrees inside it. Connectedness forces the host to be exactly $F$. Such an $F$ for $d\ge3$ is not uniformly prime by Theorem~\ref{uni:thm:degree}. The unrestricted class contains $K_{d+1}$ for $n\ge d+1$, or $K_{d,d}$ for the bipartite class when $n\ge2d$, proving impossibility.
\end{proof}

\begin{corollary}[Sharp degree threshold for disconnected cores]\label{cor:disconnected-degree-budget}
Let $G$ be any nonempty finite simple graph, possibly disconnected, and let $\Delta=\Delta(G)\ge2$. Put $\epsilon=1$ if $G$ has a $\Delta$-regular connected component, and $\epsilon=0$ otherwise. Then the minimum maximum-degree budget for connected uniformly prime induced hosts of every sufficiently large order is
\[
 \boxed{\displaystyle \max\{2,\Delta+\epsilon\}.}
\]
For $\Delta\ge3$, or for $\Delta=2$ and $\epsilon=1$, a sufficient host order is $O_\Delta(|V(G)|)$, with every larger order possible. The same statements hold with bipartite hosts when $G$ is bipartite. For $\Delta\le1$ the asymptotic budget is two, with linear sufficient order.
\end{corollary}
\begin{proof}
The lower bounds follow from degrees, connectivity and the impossibility of attaching a new vertex to a saturated regular component; if the budget is below two, connected hosts have at most two vertices. For a budget $D=\Delta+\epsilon\ge3$ every component has an available vertex of degree less than $D$. Join each component by one edge to a distinct vertex of a new backbone path, as in the theorem. This forms a connected graph of order at most $2|V(G)|$, with a spare backbone endpoint, so the degree-preserving linear extension theorem applies. The backbone and added tree preserve bipartiteness when needed. If the required budget is two, all components are paths, including singletons. Lay them in order on one longer path, leaving at least one unselected vertex between consecutive components; this is an induced embedding in every path of order at least $|V(G)|+c(G)-1$, where $c(G)$ is the number of components. Every path is uniformly prime. This also treats $\Delta\le1$.
\end{proof}

Alon and Nenadov~\cite{AlonNenadov2019} proved that unrestricted induced-universal hosts for all $n$-vertex graphs of maximum degree $d\ge2$ have optimal order $\Theta_d(n^{d/2})$. The restriction here is on the \emph{host} degree as well as the target degrees. The counting lower bound in Theorem~\ref{thm:degree-bounded-simultaneous} does not require a uniformly prime host; the new arithmetic extension is what permits uniform primality and a sharp host degree budget without changing that logarithmic order. More generally, the lower bound with $B=B(n)$ remains valid even for growing $B$. In particular a polynomial-order induced-universal host for the connected bipartite restricted family must have $B=\Omega_d(n^{d/2-1})$ (with the implicit constant also accommodating its fixed polynomial order bound). This contrast is different from seeking a separately chosen linear-order host for each individual core.

\begin{theorem}[Degree threshold and abundant high-girth examples]\label{thm:subcubic-unbounded-graphs}
Fix an integer $d\ge3$, put $h=d/2$, and take
\[
 0<c<\frac{2}{h(eh)^h}.
\]
There exist $b_d>0$ depending only on $d$ and $A=A(d,c)>0$ such that, for every sufficiently large integer $N$, at least $\exp(b_dN\log N)$ pairwise nonisomorphic connected bipartite uniformly prime graphs $G$ of order $N$ satisfy, with $L=\log N$ and $\ell=\log L$,
\[
\begin{aligned}
 \Delta(G)&=d,& |E(G)|-N+1&\ge b_dN,\\
 \tau(G)&\ge c\,\frac{L^h}{\ell},&
 \operatorname{girth}(G)&\ge \frac{L+\ell-\log\ell-A}{\log(d-1)} .
\end{aligned}
\]
Every connected uniformly prime graph of maximum degree at most two has template complexity one. Thus three is the exact degree threshold for unbounded template complexity, even in the connected bipartite class.
\end{theorem}
\begin{proof}
We first estimate the number of allowable differences for a small prime support. We then count regular multigraphs for which this restriction remains impossible after a controlled number of deletions. Finally we separate the two starting parities by a tree attachment.

\emph{Smooth differences.}
Choose $hc/2<\gamma<(eh)^{-h}$ and set $y=\gamma L^h$, $s=\pi(y)$. For some $\kappa=\kappa(d,\gamma)>0$ we have
\[
 \log\Psi(N,y)\le (1-1/h)L-\kappa L/\ell.
\]
Indeed, take $\sigma=1-1/h-1/(h\ell)$ in Rankin's inequality. This parameter stays in a compact subinterval of $(0,1)$. Uniformly there,
\[
 \log\prod_{p\le y}(1-p^{-\sigma})^{-1}
 =(1+o(1))\frac{y^{1-\sigma}}{(1-\sigma)\log y}.
\]
For the first powers this follows by partial summation from the prime number theorem. The boundary term is asymptotic to $y^{1-\sigma}/\log y$, and the integral
$\sigma\int_2^y\pi(t)t^{-1-\sigma}\,dt$ contributes
$(\sigma/(1-\sigma)+o(1))y^{1-\sigma}/\log y$ by splitting at $\sqrt y$ and integrating by parts on the upper range. Higher powers contribute
$O(\sum_{2\le j\le y}j^{-2\sigma})=O((1+y^{1-2\sigma})\log y)$, negligible uniformly. Since $(1-\sigma)\log y=\ell+O(1)$ and $y^{1-\sigma}=(e\gamma^{1/h}+o(1))L$, this gives
\[
 \log\Psi(N,y)\le (1-1/h)L+
 \left(-1/h+e\gamma^{1/h}+o(1)\right)L/\ell,
\]
as required. Replacing the primes in any support of size at most $s$ in increasing order by the first primes injects the corresponding positive differences into these smooth numbers. Each difference occurs on at most $N$ pairs of offsets. Thus for each support there are at most
\[
 M=\left\lceil N^{2-1/h}\exp(-\kappa L/\ell)\right\rceil
\]
available unordered pairs.

\emph{Counting after deletion.}
Let $C_d\ge2$ be the constant in Theorem~\ref{thm:matched-extension}, and let $n=2m$ be the largest even integer at most $(N-7)/C_d$. Choose a fixed $0<\rho<h\kappa/8$ and put $R=\lfloor\rho n/\ell\rfloor$. Call a $d$-regular bipartite multigraph on $n$ vertices exceptional if, after deleting at most $R$ edge occurrences, its vertices inject into the $N$ offsets with all remaining differences supported on at most $s$ primes. The number of exceptional isomorphism classes is at most
\[
 (s+1)N^s\,2^N\binom{M+hn}{hn}\binom{N^2+R}{R}.
\]
Indeed, choose the support below $N$ and the occupied offsets. Record the surviving edges as a multiset of at most $hn$ allowable pairs, and the deleted edges as a multiset of at most $R$ arbitrary pairs. These data determine the original graph up to isomorphism, including parallel edges. The two multiset counts allow unused capacity.

Since $M/n\to\infty$ and $\log n=L+O_d(1)$, the logarithm of the first binomial coefficient is at most
\[
 hn\log\frac{e(M+hn)}{hn}
 =(h-1)n\log n-h\kappa nL/\ell+O_d(n).
\]
The last binomial coefficient has logarithm at most $3RL$ for large $N$. The other factors cost $O(N+sL)=o(nL/\ell)$ in the logarithm. Hence the logarithm of the exceptional count is at most
\[
 (h-1)n\log n-\tfrac12h\kappa nL/\ell.
\]

\emph{Short cycles.}
Use two labeled parts of size $m$ and take $d$ ordered perfect matchings. Require the first two to form a Hamilton cycle $H$ and choose the others independently and uniformly, allowing coincidences. There are $(m!)^{d-1}(m-1)!$ tuples, since the relative permutation of the first two matchings must be an $m$-cycle. Distinguish edges by matching index, counting each pair of parallel edges as a cycle of length two. Put
\[
 g=\left\lfloor\frac{L+\ell-\log\ell-A}{\log(d-1)}\right\rfloor .
\]
Conditionally on the first two matchings, the expected number of $j$-cycles for $2\le j\le g$ is at most
\[
 \frac{4d(d-1)^{j-1}}{2j}.
\]
To see this, count oriented cycles with a distinguished starting vertex and first edge. There are at most $d(d-1)^{j-1}$ matching-index words since consecutive indices differ. Each realizable word uses a random matching, as $j<n$. For each \emph{fixed} word rotate the starting point by a fixed amount so that its last edge is random. This gives a bijection of its realizations with those of the rotated word, even if the word is periodic. If $t$ edges are random, there are at most $nm^{t-1}$ vertex sequences, since fixed edges determine the next vertex and the last edge closes the cycle. In a random matching the probability of $a$ required distinct compatible edges is $1/(m)_a$, where $(m)_a=m(m-1)\cdots(m-a+1)$, and incompatible requirements have probability zero. Retain only genuine cycles, so that no edge of a given matching is required twice. The expected number for the word is at most
\[
 nm^{t-1}(m-j)^{-t}\le 2\left(\frac{m}{m-j}\right)^j\le4
\]
uniformly since $g=O_d(\log N)$. In the original sum every cycle occurs $2j$ times, including four times for two parallel edges. This proves the estimate.

Summing, splitting at $g/2$, gives expected total
\[
 O_d\big((d-1)^g/g\big)=O_d(e^{-A}N/\ell).
\]
Choose $A$ large enough that this is at most $R/4$. At least half the tuples have at most $R/2$ short cycles. At most $(d!)^m$ tuples give the same labeled multigraph, by assigning the edge occurrences at each left vertex to matching positions. Dividing also by $n!$ and applying Stirling's formula gives at least
$\exp((h-1)n\log n-O_d(n))$ isomorphism classes. The exceptional count is negligible compared with this bound.

\emph{Completion and parity.}
For each remaining class choose such a tuple. From every short cycle choose one edge outside $H$ and delete the union of those choices. If there are no short cycles, delete one edge outside $H$, possible since $d\ge3$. At most $R$ edges are deleted. The resulting graph $F$ is simple, contains $H$ and hence a perfect matching, has girth greater than $g$, and has a vertex of degree less than $d$. At most $2R=o(n)$ vertices have lost degree, so some vertex still has degree $d$.

Set $q=4$ for even $N$ and $q=7$ for odd $N$. Apply the even case of Theorem~\ref{thm:matched-extension} to $F$ at order $N-q\ge C_dn$. Its construction gives a balanced bipartite extension since the added path corona and $F$ have perfect matchings. The first backbone vertex $w$ has degree two and receives the smallest odd label of the interval, because the first pair is reserved.

Use this construction on the last $N-q$ labels. On the first $q$ labels put a tree with vertices $1,\ldots,q$ and edges $12,23,24$, adding $45,56,57$ for $q=7$. Join vertex $1$ to $w$. Measure offsets from the first label of the even block, so $w$ has offset $b=0$ or $1$. The following rows give the offsets in vertex order:
\[
\begin{array}{c|r|rrrrrrr}
 q&b&1&2&3&4&5&6&7\\ \hline
 4&0&-4&-2&-3&-1&&&\\
 4&1&-1&-3&-4&-2&&&\\
 7&0&-1&-2&-3&-4&-6&-7&-5\\
 7&1&-7&-5&-6&-4&-3&-2&-1
\end{array}
\]
Each row uses precisely the reserved labels. On each new edge, including the bridge, the labels are consecutive or both odd with difference a power of two. The resulting fixed graph $G$ is therefore uniformly prime. Its maximum degree is $d$, and all cycles remain in $F$. Its cycle rank is at least $(h-1)n-R+1$. The attached tree has bipartition sizes $3,1$ or $5,2$, giving an imbalance of two or three in $G$.

By Theorem~\ref{thm:parity-separated-support}, the two parity cover numbers add. If either were at most $s$, an inclusion-minimal cover for that parity would use at most $s-1$ odd primes, hence at most $s$ primes including two. Restricting one template to $F$ would make the original multigraph exceptional. Consequently
\[
 \tau(G)\ge 2(s+1),\qquad
 \frac{2s\ell}{L^h}\longrightarrow\frac{2\gamma}{h}>c
\]
by the prime number theorem.

\emph{Multiplicity.}
Fix a labeled representative of one completed isomorphism class. Choose the $n$ original vertices and restore the deleted multiset to their induced graph. Thus at most $2^N\binom{N^2+R}{R}$ original classes can yield it. The logarithm of this loss is $O(N+RL)=o(n\log n)$. The logarithm of the number of completed classes is therefore at least $(h-1-o(1))n\log n$. Since $n/N\to1/C_d$, we may take $b_d=(h-1)/(4C_d)$ for both conclusions.

Finally a connected graph of maximum degree at most two is a path or a cycle. For a cycle of order $N$ choose the first label to be a positive multiple of every prime below $N$. It can only be adjacent to its successor, excluding a cycle. A path, including a singleton, has a single consecutive template.
\end{proof}

For each fixed $d\ge3$, the logarithm of the number of classes in the theorem has order $N\log N$, since even labeled graphs with at most $dN/2$ edges number at most $\exp(O_d(N\log N))$. The examples have linear cycle rank. The exact four-template family above concerns subcubic trees, for which the counting argument gives no unboundedness conclusion.

\subsection{A refined parity obstruction and a finite four-template bound}

For a graph $G$, let $\beta(G)$ be the largest size of an independent set of vertices of degree at most two such that every vertex of $G$ has at most two neighbors in the set. This strengthens the independent-set obstruction used for the exact four-template family.

\begin{proposition}[Neighborhood-sensitive parity-cover obstruction]\label{prop:parity-beta}
Write $m_\epsilon$ for the number of even labels in an interval of order $N$ beginning with parity $\epsilon$. If $G$ is uniformly prime and $m_\epsilon>0$, then
\[
 k_\epsilon(G)\ge \left\lceil\frac{m_\epsilon}{\beta(G)}\right\rceil .
\]
In particular $\beta(G)<m_\epsilon$ excludes a single template covering this parity. Moreover, if a two-template parity cover has odd prime support $\{3\}$, then $\beta(G)\ge m_\epsilon-\lceil m_\epsilon/3\rceil$.
\end{proposition}
\begin{proof}
For every even-label offset $t$ (that is, $t+\epsilon$ even), choose a positive test start $a_t$ of parity $\epsilon$ with $a_t\equiv-t\pmod p$ for every odd prime $p<N$. Such starts exist by the Chinese remainder theorem. At that start the label at offset $t$ is divisible by every prime below $N$ (including two if $N>2$). In a valid template the vertex at that offset has all incident differences one: any larger difference less than $N$ has a prime divisor shared with this label.

In any covering template consider the set of vertices whose offsets are among these $t$ and for which the template is valid at the corresponding $a_t$. They have degree at most two, and all incident edges have unit difference. They form an independent set, since the template, if this set is nonempty, is valid at a start of parity $\epsilon$ and none of its even-label vertices can be adjacent to another even-label vertex. Any vertex has at most two unit-difference neighbors. Hence each template covers at most $\beta(G)$ of the $m_\epsilon$ test offsets. A cover has to cover all of them, proving the first inequality; in particular $\beta(G)>0$ if $m_\epsilon>0$.

For the last statement use the two-template cover of the specified parity. Their forbidden offset residues modulo three are disjoint, or a CRT choice with that parity and their common residue would invalidate both. Therefore at least one row has at most one forbidden residue modulo three. For that template, every even-label offset outside its forbidden residue has all incident differences one: the only possible odd prime divisor of a nonunit difference is three, because the global odd support is $\{3\}$. The even-label offsets progress by two and hence at most $\lceil m_\epsilon/3\rceil$ of them belong to one residue modulo three. The vertices at all remaining even offsets constitute a set counted by $\beta(G)$, proving the bound.
\end{proof}

\begin{theorem}[Exhaustive four-template bound through order twenty]\label{thm:subcubic-twenty}
Every tree of maximum degree at most three and order at most twenty is uniformly prime and has template complexity at most four. The bound is sharp at orders twelve, fourteen, fifteen, and every order from sixteen through twenty.
\end{theorem}
\begin{proof}
The upper bound is computer-assisted with independently verifiable finite certificates. The file \texttt{subcubic20\_certificates.jsonl.gz} contains one edge list for every isomorphism class of subcubic trees of orders three through twenty together with covering offset vectors. Orders one and two are trivial paths. The independent verifier \texttt{verify\_subcubic20.py} checks that every supplied graph is a tree with the required degree bound and that their unrooted canonical encodings are distinct within each order. Its tree encoding uses the middle vertex or the two middle vertices of a diameter path as the center, sorting the rooted child encodings recursively; when there are two centers it encodes the two rooted halves in an unordered pair. This is a complete invariant of unrooted trees, because their centers are invariant under isomorphism and rooted codes are complete by induction.

Exhaustiveness is checked at each order by adjoining a leaf to every vertex of degree less than three in every previous-order tree and comparing the set of canonical encodings with exactly the supplied set. This procedure is complete since deleting any leaf of a nontrivial subcubic tree yields a smaller subcubic tree. The counts are as follows:
\begin{center}
\small
\begin{tabular}{r r@{\qquad}r r@{\qquad}r r@{\qquad}r r}
\toprule
$N$ & Types & $N$ & Types & $N$ & Types & $N$ & Types\\
\midrule
1&1&6&4&11&66&16&2410\\
2&1&7&6&12&135&17&5098\\
3&1&8&11&13&265&18&11020\\
4&2&9&18&14&552&19&23846\\
5&2&10&37&15&1132&20&52233\\
\bottomrule
\end{tabular}
\end{center}
The total is $96,840$ isomorphism types.

For even order it suffices to certify a two-template even-start cover, since reflection of its offsets exchanges the starting parities (as in Theorem~\ref{thm:parity-separated-support}). For odd order, two templates per parity are verified directly, with one nineteen-vertex instance certified instead by four joint templates on the full residue product for primes $2,3,5$. The parity certificates use differences supported on $\{2,p\}$ for one odd prime $p$ and prescribe complementary sets modulo $p$ containing the forbidden offset residues of the two respective rows. The verifier checks each vector is a permutation and all edge differences are supported on the stated primes. It checks the numerical parities on even differences and the coprimality of the labels for every indicated starting residue modulo $2p$ (or modulo $30$ for the joint certificate). These finite tests imply the covering property for all positive starts: no other prime divides any edge difference. For the even orders the reflected rows are checked as well. The verifier checks all types, not merely the success of a search or a sample of starting integers.

For sharpness at order twelve, take the tree whose degree-three core is a three-vertex path, with one leaf attached at its middle and two pendant paths of length two at each endpoint. Its bipartition sizes are seven and five, and its degree-at-most-two induced subgraph is four disjoint edges and one singleton. Thus $\beta\le5<6$; Proposition~\ref{prop:parity-beta} excludes a single template on both parities, and Theorem~\ref{thm:parity-separated-support} gives $\tau\ge4$. At order fourteen lengthen one of its length-two pendant paths by two. The bipartition imbalance remains two and the upper bound on $\beta$ increases by just one, remaining smaller than seven, so the same argument applies.

At order fifteen take three branches from a central vertex. Two lead directly to vertices each supporting two paths of length two. The third leads by a path of length two to a vertex supporting two leaves. Its bipartition sizes are nine and six, and its degree-at-most-two subgraph is four disjoint edges and three singletons (the internal vertex of the length-two connector and the two leaves at its far end). A maximum independent set of these low-degree vertices has size seven and must include all three singletons. But they all neighbor the same degree-three vertex, so a set counted by $\beta$ has size at most six. Both possible even-label counts are at least seven. Thus $\tau\ge4$, as before. Theorem~\ref{thm:subcubic-exact-four} supplies sharpness at all orders at least sixteen. Combining with the certified upper bound completes the proof.
\end{proof}

The finite bound applies through order twenty-two.

\subsection{Sharp neighborhood bounds and structural template constructions}

\begin{theorem}[Exact minimum of the neighborhood-sensitive invariant on subcubic trees]\label{thm:subcubic-beta-extremal}
For every tree $T$ of order $N\ge3$ and maximum degree at most three,
\[
 \boxed{\displaystyle \beta(T)\ge\left\lceil\frac{N+2}{3}\right\rceil .}
\]
This is sharp at every order $N\ge3$. At orders one and two the minimum is one.
\end{theorem}
\begin{proof}
For a path the invariant is its usual independence number, $\lceil N/2\rceil$, giving the bound for $N\ge3$. Otherwise let $b\ge1$ be the number of degree-three vertices, called branch vertices. There are $\ell=b+2$ leaves. Deleting the branch vertices leaves a disjoint union of paths: $\ell$ terminal components, each containing a leaf, and $c$ internal components between two branch vertices. A direct edge between branch vertices does not give a component. Suppressing the internal degree-two vertices and terminal paths gives a tree on the $b$ branch vertices. Let $o$ be the number of odd-order path components after deletion. A maximum independent set on each component has size equal to its order rounded upwards after division by two, so their total size is
\[
 A=\frac{N-b+o}{2}.
\]
Moreover $N-b\ge 2(\ell+c)-o$, since every even component has order at least two and every odd one order at least one.

We choose the alternating independent set on each path. An odd-order component may have both endpoints selected; an even-order component has two equally large alternating choices, avoiding either specified endpoint. The only possible remaining violation in the definition of $\beta$ is at a branch vertex with all three neighbors selected. Call a branch vertex critical if all three neighbors have degree at most two; noncritical branch vertices cannot violate the condition, since no branch vertex is selected.

Form a forest on the critical vertices using those even-order internal path components which join two critical vertices. It is a forest because the suppressed branch graph is a tree. A component of this forest that has an incident even-order terminal path, or an incident even-order internal path ending at a noncritical branch vertex, can be rooted at such an incident vertex. Choose the alternating set on the incident path so as to avoid the neighbor of that root. Orient the forest edges away from the root, choosing the alternating set on each corresponding even path to avoid the neighbor of its child vertex. Every vertex of this component now has at least one unselected neighbor. The choices at noncritical ends do not matter, so there is no conflict between components.

For a component having no such incident even path, choose an arbitrary root and carry out the same orientation of the internal even paths. Only its root can violate the condition; if it does, remove one selected neighbor. Let $q$ count the components of this latter kind. A component of size $t$ among them has exactly $t-1$ even internal paths between its critical vertices. All its other $3t-2(t-1)=t+2$ incidences are with odd-order path components. (Its vertices have no direct branch neighbors, by criticality.) An odd terminal component can be counted once in these incidences and an odd internal component at most twice. If $o_T,o_I$ count the two kinds of odd components, then
\[
 3q\le o_T+2o_I\le o+c,
\]
since $o=o_T+o_I$ and $c\ge o_I$. Removing at most $q$ selected neighbors leaves a set counted by $\beta(T)$, because no vertex has more than two selected neighbors and it remains independent and supported on vertices of degree at most two. Thus
\[
 \beta(T)\ge A-q\ge\frac{3N-3b+o-2c}{6}
 \ge\frac{N+2}{3},
\]
where the last step uses $N\ge3b+4+2c-o$ from the component count. Integrality gives the result.

For sharpness when $N\ge5$, write $N=3b+4-j$ with $b\ge1$ and $0\le j\le2$. Take a path on $b$ vertices (a singleton when $b=1$); at each vertex append enough length-two paths to bring its degree to three. There are $b+2$ such paths. Shorten any $j$ of them to length one. The result has order $N$, and its low-degree induced subgraph has $b+2$ components of orders one or two, so its independence number is $b+2=\lceil(N+2)/3\rceil$. This is an upper bound for $\beta$, proving equality by the lower bound. The four-vertex star gives equality at order four (at most two of its leaves can be selected); the three-vertex path gives equality at order three. The remaining orders are immediate.
\end{proof}

Thus the neighborhood obstruction in Proposition~\ref{prop:parity-beta} alone cannot force three templates on a specified parity of a subcubic tree: even with the larger even-label count $m_\epsilon\le\lceil N/2\rceil$, the bound $\lceil m_\epsilon/\beta(T)\rceil$ never exceeds two. Moreover $\lceil(N+2)/3\rceil\ge m_\epsilon-\lceil m_\epsilon/3\rceil$, so the additional necessary condition for the single odd supporting prime three always holds in this class. Further obstructions would have to use more than these sizes of eligible independent sets.

\begin{lemma}[Block-boundary attachment]\label{lem:spine-boundary-block}
Let $T$ be a tree consisting of a distinguished vertex $v$ and either no other vertex, or one rooted tree $A$ attached to $v$ by an edge to its root. Suppose $A$ satisfies the rooted binary hypotheses of Theorem~\ref{thm:binary-dyadic-child}. Then on a consecutive block of order $|V(T)|$, the vertex $v$ may receive either boundary label, with every edge difference a power of two, by templates depending only on the starting parity and the chosen boundary.
\end{lemma}
\begin{proof}
For the left boundary $b$, put $v$ at $b$. On the remaining block starting at $b+1$, if $b$ is even use the odd-start template of $A$ with its root at $b+1$; if $b$ is odd use its even-start template with the preceding-odd-label property. Either gives a coprime attaching edge of power-of-two difference as well as the required internal edges. Reflect the construction to put $v$ at the right boundary, using the template appropriate to the parity at that end. A singleton needs no attaching edge.
\end{proof}

\begin{theorem}[Six-template bound for short branches along a spine]\label{thm:short-spine-six}
Suppose a tree $T$ is formed from a path of spine vertices by attaching at most one rooted tree of order at most three to each spine vertex, using one edge to its root. Then $T$ is uniformly prime and
\[
 \tau(T)\le6.
\]
In particular, this applies when each spine vertex supports at most one pendant path of arbitrary length from zero through three. All six templates can be chosen with prime support contained in $\{2,3\}$.
\end{theorem}
\begin{proof}
Let $l_1,\ldots,l_k$ be the orders of the spine blocks, each comprising its spine vertex and its attached tree if present. Thus $1\le l_i\le4$. Each side tree has at most two children per vertex and satisfies the dyadic-child-order condition, simply because it has order at most three. Apply Lemma~\ref{lem:spine-boundary-block} within each of the successive consecutive blocks, choosing its spine vertex at its left end $L$ or its right end $R$. All internal edges are verified and have power-of-two differences. We show that the left/right choices can be made for every starting residue modulo six with all interblock edge differences supported on $\{2,3\}$.

Suppose a block has length $l$ and begins at $b$, so the next block of length $m$ begins at $b'=b+l$. Say its left choice is safe if $\gcd(b,l)=1$. We maintain that the left choice of the current block can be reached by valid interblock choices, and that if its left choice is not safe, its right choice can also be reached. The initial block satisfies both assertions. To reach the next left choice, use $L\to L$ (difference $l$) if the current left choice is safe; otherwise use $R\to L$ (difference one), available by induction.

If the next left choice is not safe, then either $m$ is two or four and $b'$ is even, or $m=3$ and $b'$ is divisible by three. Whenever the current right choice is available, use $R\to R$, of difference $m$: its first label is $b'-1$, coprime to $m$ in precisely these cases. Otherwise the current left choice is safe, and we use $L\to R$, of difference $l+m-1$. For $m=2$ or $4$, the next start even and current safety require $l=1$ or $3$ and $b$ odd (the even lengths $2,4$ would preserve odd parity). When $l=1$ the difference is $m$, and when $l=3$ the difference is $4$ or $6$; in the latter case current safety also excludes divisibility of $b$ by three. In each case the edge is coprime. For $m=3$, current safety and $3\mid b+l$ exclude $l=3$. If $l=1$, the difference is three and $b\not\equiv0\pmod3$; if $l=2$, the difference is four and $b$ is odd; if $l=4$, the difference is six, $b$ is odd and $b\equiv2\pmod3$. These are all cases. Thus the invariant persists, with every used difference among $1,2,3,4,6$.

Every interblock test depends only on the starting residue modulo six. Choose a successful sequence of orientations for each of these six residues, then the parity-dependent internal templates. These choices are fixed offset templates for the given tree and cover all starts.
\end{proof}

\begin{theorem}[Prime-power spine blocks and residue-graph coloring]\label{thm:prime-spine-residue}
Fix an odd prime $p$. Let a tree consist of a spine path with at most one side tree attached at each vertex. Each side tree, rooted at its attachment neighbor, satisfies the hypotheses of Theorem~\ref{thm:binary-dyadic-child}. Suppose every spine block has order $1$ or $p^h$ for some $h\ge1$. Give the blocks their consecutive offset intervals in spine order. For each maximal run of nonsingleton blocks, let $r$ be the starting offset of that run modulo $p$. Let $R$ be the graph on $\mathbb Z/p\mathbb Z$ consisting of the edges $\{r-1,r\}$ for these runs. Then
\[
 \boxed{\tau(T)\le 2\chi(R)\le6.}
\]
In particular the bound is four when the run-start residues omit at least one residue modulo $p$. If all side trees are paths rooted at an endpoint, the stronger bound $\tau(T)\le\chi(R)\le3$ holds.
\end{theorem}
\begin{proof}
Each nonsingleton block can use its left or right boundary as the spine label by Lemma~\ref{lem:spine-boundary-block}. Throughout a run, the blocks have lengths divisible by $p$, so their starts have the same offset residue $r$. Choose all left orientations in the run, or all right orientations. In the left choice the internal spine edges of the run, and the edge from its last block to a following singleton if present, have differences which are powers of $p$ and whose two offsets are $r\bmod p$. The edge from a preceding singleton, if present, has difference one. In the right choice the internal edges and the incoming edge from a preceding singleton have prime-power differences with offsets $r-1\bmod p$, while the outgoing edge to a singleton is consecutive. These assertions follow by subtracting successive boundary labels. Between singleton blocks the differences are one.

Take a proper coloring of $R$ with $\chi(R)$ colors. For each color class $C$, a run edge $\{r-1,r\}$ cannot have both ends in $C$. Thus choose the left orientation if $r\notin C$, and otherwise the right orientation, for which $r-1\notin C$. All resulting prime-power spine edges have forbidden start-offset residues outside $C$. The labeling therefore works for every start $a$ with $-a\bmod p\in C$, provided the internal block templates of the correct parity are used. This gives two fixed templates per color (one for each starting parity) and works for all starts. The residue graph is a subgraph of the $p$-cycle, so has chromatic number at most three, and is bipartite if any of its cycle edges is missing.

If every side tree is a path rooted at an endpoint, its block can be labeled consecutively from its chosen spine endpoint, independently of parity. All interblock differences are one or powers of the odd prime $p$. Thus the two parity templates for each color coincide and just $\chi(R)$ templates suffice.
\end{proof}

\begin{theorem}[Six block templates versus two unrestricted templates]\label{thm:block-model-gap}
Consider a fixed spine with side paths, and call a template an ordered-block template if the spine vertices and their respective side paths occupy disjoint consecutive blocks of their prescribed orders in spine order (in either numerical direction), with each spine vertex at a boundary of its block. There are infinitely many subcubic uniformly prime trees for which the minimum size of a cover restricted to ordered-block templates is six, even though their unrestricted template complexity is exactly two.
\end{theorem}
\begin{proof}
Use the spine block word
\[
 (\underbrace{1,\ldots,1}_{s},1,3,1,3,1,3,1,2,1),\qquad s\ge0\text{ even},
\]
with a path of length $l-1$ attached to each block vertex of order $l$. This tree has order $16+s$. The seed ($s=0$) has bipartition sizes nine and seven: its nine spine vertices contribute five and four, the three length-two side paths contribute one vertex to each class, and the length-one side path at the eighth spine vertex adds one to the larger class. The initial $s$-edge extension contributes equally to both classes. Hence no template valid somewhere can work on both starting parities, by Theorem~\ref{thm:parity-separated-support}.

In an increasing ordered-block template, a triple block flanked by singleton blocks has a preceding singleton at offset $t$ and the following singleton at offset $t+4$. Its spine label is at $t+1$ or $t+3$. The two edges to the singleton blocks therefore have differences one and three, or three and one, respectively; the forbidden residue modulo three of the difference-three edge is $t+1$ or $t$, respectively. For the three successive triple blocks in the displayed word the preceding singleton offsets are $s,s+4,s+8$. Modulo three the available pairs of forbidden residues form all three edges of a triangle. Choosing one residue from each pair requires at least two distinct residues. So every such template can be valid for at most one start residue modulo three. Decreasing block order gives the same restriction by reflecting the offsets. Combined with the starting-parity restriction, each template covers at most one of the six residue classes modulo six, whether or not it has additional supporting primes. Thus any ordered-block cover has size at least six. The proof of Theorem~\ref{thm:short-spine-six} gives such a cover of size six.

On the other hand, for the sixteen-vertex seed use an even-start template assigning the nine spine vertices offsets $0,1,\ldots,8$ in their order. At spine offsets $1,3,5$ put the two side-path offsets respectively $9,10$; $11,12$; $13,14$ in their outward order. At spine offset seven put its extra leaf at offset fifteen. Every nonunit difference is eight between odd labels, and all other edges are consecutive. This is a parity template with the first spine vertex at the first label. Reflection gives an odd-start template with the first spine vertex at the last label, since sixteen is even. For even $s$, extend the first spine vertex by a path of length $s$: for even starts use the seed on the final sixteen labels and the preceding labels consecutively on the new path; for odd starts use the reflected seed on the first sixteen labels and the subsequent labels consecutively on the new path. Both joining edges are consecutive. Hence two unrestricted templates cover every start, and degree three rules out one. This proves the strict separation at every stated order.
\end{proof}

In particular a six-template lower bound proved by forcing all labels into consecutive spine blocks is not an unrestricted lower bound: even arbitrarily large trees of true complexity two can require six templates in that model.

\begin{corollary}[Exhaustive subcubic four-template bound through order twenty-two]\label{cor:subcubic-twentytwo}
Every subcubic tree of order at most twenty-two is uniformly prime with template complexity at most four. In addition to the sharp orders in Theorem~\ref{thm:subcubic-twenty}, the bound is sharp at orders twenty-one and twenty-two.
\end{corollary}
\begin{proof}
Extend the independent certificate procedure of Theorem~\ref{thm:subcubic-twenty} by leaf insertion at orders twenty-one and twenty-two. There are respectively $114,796$ and $254,371$ unrooted subcubic tree types at these orders, compared with $96,840$ through order twenty. The consolidated certificate file \texttt{subcubic22\_certificates.jsonl.gz} supplies at most four rows for each of the $466,007$ types (the first two orders being trivial), and the independent program \texttt{verify\_subcubic22.py} checks completeness and validity by exactly the diameter-centered encoding and residue tests of the earlier theorem. At order twenty-two every type has a two-template even-start certificate supported on primes two and three; reflection gives odd-start coverage. At order twenty-one the parity certificates also allow the primes five and seven where needed, and four joint certificates use primes $2,3,5$ on the full residue product. The verifier checks the actual vectors and the residue coverage, not a search success flag. Sharpness at both new orders follows from Theorem~\ref{thm:subcubic-exact-four}.
\end{proof}

\subsection{Residue-domain recursion and mixed prime-power branches}

The dyadic boundary construction extends to other prime powers, but in a tree using several primes the congruence conditions on successive child blocks must be propagated together. The following recursive criterion does this without enumerating tree types or individual intervals.

\begin{theorem}[Residue-domain boundary recursion]\label{thm:residue-domain-binary}
Fix a finite nonempty set of primes $\mathcal P$ and put $M=\prod_{p\in\mathcal P}p$. Let $T$ be a rooted tree with at most two children at every vertex. For a nonempty set $C\subseteq\mathbb Z/M\mathbb Z$, consider two states:
\begin{itemize}
\item $F(C)$: a single offset template valid on every start $a\bmod M\in C$, with root at $a$;
\item $A(C)$: a single such template whose root is also coprime to the preceding label $a-1$.
\end{itemize}
In both states all edge differences, and also the difference to the preceding label in state $A(C)$, must have prime factors only in $\mathcal P$. The following rules certify states recursively:
\begin{enumerate}
\item A leaf has every $F(C)$ and $A(C)$ state. Every certified $F(C)$ also certifies $A(C)$.
\item For a unary root with child $U$, state $A(C+1)$ of $U$ certifies $F(C)$ of the root.
\item For a binary root, choose either ordering $X,Y$ of its child subtrees, with $d=|V(X)|+1$ supported on $\mathcal P$. If $\gcd(c,d)=1$ for every $c\in C$, state $A(C+1)$ of $X$ and state $F(C+d)$ of $Y$ certify $F(C)$ of the root.
\item With the same choice of children, if $\gcd(c-1,d)=1$ for every $c\in C$, state $A(2-d-C)$ of $X$ and state $A(C+d)$ of $Y$ certify $A(C)$ of the root.
\end{enumerate}
All translations and reflections of residue sets are modulo $M$. The coprimality tests on residue classes are well-defined because each prime divisor of $d$ divides $M$. If certified domains at the root cover $\mathbb Z/M\mathbb Z$, their templates certify uniform primality, with complexity at most the number of domains in the cover. For fixed $\mathcal P$ all these tests, including the minimum set cover among the certified root domains, require a linear number of operations in the order of the tree (with a constant depending on $\mathcal P$).
\end{theorem}
\begin{proof}
It is enough to construct offset vectors satisfying the stated conditions for all integer starts in each domain; allowing negative starts is harmless since the tests are divisibility tests. A singleton has its root at the first label, at unit distance from the preceding label. For a unary root put it at $a$ and use the child's boundary-access template on the remaining interval starting at $a+1$.

For the third rule, put the root at $a$, use the first child block $[a+1,a+d-1]$ for $X$, and assign the remaining interval starting at $a+d$ to $Y$. The first connecting edge uses the access property of $X$, while the second has difference $d$ and is coprime by the domain assumption. The root is consecutive with the preceding label.

For the fourth rule, put $X$ on $[a,a+d-2]$ by reflecting its access template from the virtual interval $[2-d-a,-a]$: negate each virtual label. The preceding virtual label is $1-d-a$, whose negative is $a+d-1$. Thus its access property joins the root of $X$ to the new root at $a+d-1$. The block for $Y$ starts at $a+d$, and its access property gives the other connecting edge. The new root is at distance $d$ from $a-1$, which is coprime by the domain assumption. All edges inside blocks retain their prime supports and coprimality, and the used intervals partition the full interval in both layouts. Each operation fixes offsets for the entire domain, not merely for one numerical representative.

A bottom-up computation stores the two state flags for each nonempty domain at each vertex, and a witness rule for each true flag. The number of domains is $2^M-1$ and at binary vertices there are just two child orderings to test. Subtree orders are computed bottom-up; the masks specifying prime support of integers at most $|V(T)|$ can be precomputed in $O_{\mathcal P}(|V(T)|)$ operations by repeatedly stripping primes in $\mathcal P$ (or by a recurrence from $d/p$ for a prime $p\in\mathcal P$ dividing $d$). The residue tests and the set-cover optimization at the root have constant cost for fixed $\mathcal P$. Backtracking and applying the interval translations constructs an offset vector in linear time for each chosen domain. Hence the asserted complexity bound holds. No completeness for unrestricted offset templates is claimed.
\end{proof}

For $\mathcal P=\{2,3\}$ there are just $63$ nonempty domains. In particular two domains covering each starting parity suffice for a four-template certificate; one need not insist that the domains have equal cardinality or be disjoint.

\begin{corollary}[Prime-power child-order criterion]\label{cor:prime-child-order}
Fix any prime $p$. Let $T$ be a rooted tree with at most two children at each vertex, and suppose that at every binary vertex some child subtree has order $p^h-1$ for an integer $h\ge1$. Then $T$ is uniformly prime and $\tau(T)\le p$, with templates supported on $\{p\}$. More precisely every singleton residue domain modulo $p$ admits state $A$, and every nonzero singleton residue admits state $F$.
\end{corollary}
\begin{proof}
Use Theorem~\ref{thm:residue-domain-binary} with $\mathcal P=\{p\}$ and induct on subtree order. All singleton domains have state $A$ at unary roots, in fact state $F$. At a binary root designate a child of order $p^h-1$, so $d=p^h$. For a nonzero starting residue $c$, the third rule applies: the other child starts at residue $c+d=c\ne0$ and hence has state $F$. At residue zero, the fourth rule applies because $p\nmid c-1$ and both required child access states exist by induction. This proves the assertions and covers every start. When $p=2$ this is Theorem~\ref{thm:binary-dyadic-child}; for $p=3$ it includes trees with designated child orders $2,8,26,\ldots$ and gives a three-template bound.
\end{proof}

\begin{theorem}[Mixed dyadic and prime-power spine construction]\label{thm:mixed-prime-spine-four}
Fix an odd prime $p$. Let $T$ consist of a spine path $v_1,\ldots,v_k$, with at most one rooted side tree $A_i$ attached by its root to $v_i$ for $i<k$, and with $v_k$ having no attached tree. Assume:
\begin{enumerate}
\item Each nonempty $A_i$ satisfies the rooted dyadic-child condition of Theorem~\ref{thm:binary-dyadic-child}.
\item Writing $d_i=1+|V(A_i)|$ for a side tree and $d_i=1$ otherwise, each $d_i>1$ is a power of two or a power of $p$.
\item No adjacent spine vertices with nonempty side trees have block orders that are powers of different primes.
\end{enumerate}
Put $s_i=\sum_{j<i}d_j$ and define $R$ to be the graph on $\mathbb Z/p\mathbb Z$ with an edge $\{-s_i,1-s_i\}$ whenever $d_i>1$ is a power of $p$. Then
\[
 \boxed{\tau(T)\le2\chi(R)\le6.}
\]
In particular $\tau(T)\le4$ whenever the offsets $s_i\bmod p$ at the $p$-power blocks omit at least one residue. This construction allows arbitrarily many dyadic and $p$-power blocks, and supports all templates on $\{2,p\}$.
\end{theorem}
\begin{proof}
Take a proper coloring of $R$ with $\chi(R)$ colors. For each color class $D$ and starting parity, consider the domain of all starts of that parity whose residues modulo $p$ belong to $D$. At each $v_i$ the subtree consisting of the remaining spine and its attached sides begins at $a+s_i$, regardless of which of the two binary layouts of Theorem~\ref{thm:residue-domain-binary} is used at previous vertices: the continuation child always starts precisely $d_j$ labels after the beginning of the current block. At a singleton use the unary rule (or the leaf rule at the end). At a dyadic block use the third rule if $a+s_i$ is odd on the domain, and the fourth otherwise. At a $p$-power block use the third rule if $-s_i\notin D$, and the fourth otherwise; the fourth is then permissible since $1-s_i\notin D$ by proper coloring.

We verify the required child states by backward induction along the spine. The designated side child in either binary layout has the appropriate access state by Theorem~\ref{thm:binary-dyadic-child}: its prime-two templates work on every residue domain of fixed parity, including the reflected one. The continuation child always has an access state by induction. When the third rule is used it must also have a first-label state. This is automatic if the next spine vertex is a singleton, by the unary or leaf rule. Otherwise the next block has the same prime by hypothesis. If this is two, the sum $d_i$ is even, so its local start is still odd; if this is $p$, its local start has the same residues modulo $p$ and $-s_{i+1}=-s_i$ there. In either case the next vertex also uses the third rule and has the first-label state. This verifies the full backward induction including all parity changes and changes of prime across singleton vertices.

There is therefore one fixed access template per color class and parity. The graph $R$ is a subgraph of the odd $p$-cycle, hence has chromatic number at most three, and at most two if any edge of the cycle is missing. The residue-omission condition is exactly that an edge is missing. The cover of all starts gives the bounds.
\end{proof}

\begin{corollary}[A mixed-prime family of exact complexity four]\label{cor:mixed-prime-spine-exact-four}
Let $u,v\ge1$ with $m=u+v\ge7$ odd. Form a spine tree by attaching a path of length $d_i-1$ at its $i$th vertex, with the block-order word
\[
 (1,\underbrace{3,\ldots,3}_{u},1,2,1,2,1,1,1,
 \underbrace{3,\ldots,3}_{v},1).
\]
Then $T$ is a subcubic uniformly prime tree of order $3m+11$ and $\tau(T)=4$. In particular the branch count is unbounded in this exact family, rather than just the length of a single extended pendant path.
\end{corollary}
\begin{proof}
The side trees are paths and so satisfy the dyadic-child condition. Changes between the two primes are separated by singleton blocks. Every block of order three starts at offset $1\bmod3$, since the sum of the seven intervening block orders $1,2,1,2,1,1,1$ is nine. Theorem~\ref{thm:mixed-prime-spine-four} with $p=3$ gives $\tau\le4$.

The spine has $m+9$ vertices, an even number. Side paths of length two contribute one vertex to each bipartition class. The two side paths of length one have their attachment vertices two positions apart along the spine, so both leaves belong to the same class. Thus the class sizes differ by two. All $m+2$ branch vertices are internal spine vertices of degree three. Removing them leaves $m$ pendant paths of order two, two pendant singletons, and the five spine path components of orders $1,1,1,3,1$. The independence number of this induced low-degree graph is $m+2+6=m+8$, so $\beta(T)\le m+8<(3m+11)/2$ for odd $m\ge7$. Both starting parities require at least two templates by Proposition~\ref{prop:parity-beta}. Theorem~\ref{thm:parity-separated-support} adds these lower bounds, yielding $\tau\ge4$ and hence equality.
\end{proof}

The residue-domain recursion on primes two and three can fail to certify any domain even when unrestricted templates exist. For example, take a three-legged spider with all three legs of length four. At any rooting with at most two children per vertex, the central vertex has two child paths of order four. Neither choice of designated child gives a supported jump, since $d=5$. Thus the two binary rules cannot certify that vertex; this is a limitation of the recursive layouts, not a lower bound for the spider (which has order thirteen and is covered by Theorem~\ref{thm:subcubic-twenty}).

\subsection{Recursive mixed-prime continuation paths}

The preceding mixed-prime criterion is stated for a single decorated spine. Its local boundary method can be applied recursively to the side trees themselves. Moreover, certain adjacent blocks based on different primes can be joined directly. The resulting criterion is not restricted to trees with a single spine carrying small or dyadic side trees.

Fix a finite nonempty prime set $\mathcal P$, and put $M=\prod_{p\in\mathcal P}p$. Call $1$ and the positive powers of primes in $\mathcal P$ allowable block orders. For allowable orders $d,e$, say that the ordered pair $(d,e)$ is compatible if at least one order is $1$, the two nonunit orders are powers of the same prime, or, writing $d=p^i,e=q^j$ with distinct primes $p,q\in\mathcal P$, every prime factor of $d+e-1$ belongs to $\{p,q\}$. This relation is symmetric.

\begin{theorem}[Recursive mixed-prime continuation paths]\label{thm:recursive-mixed-prime}
Let $T$ be a rooted tree with at most two children at every vertex. At every binary vertex designate one child as its side child and the other as its continuation child; at a unary vertex designate its only child as the continuation child. Write $d(v)=1+|V(X_v)|$ if $v$ has a side subtree $X_v$, and $d(v)=1$ otherwise. Suppose:
\begin{enumerate}
\item Every $d(v)$ is an allowable block order.
\item Whenever $w$ is the continuation child of $v$, the pair $(d(v),d(w))$ is compatible.
\end{enumerate}
Then $T$ is uniformly prime, with $\tau(T)\le M$. More precisely, for each starting residue modulo $M$ there is a fixed coprime offset template for $T$ whose root is coprime also to the preceding label. All edge differences, including the difference to that external label, are supported on $\mathcal P$. For fixed $\mathcal P$, the existence of an admissible designation and the construction of all these templates take $O_{\mathcal P}(|V(T)|)$ arithmetic operations.
\end{theorem}
\begin{proof}
We use the access state $A$ of Theorem~\ref{thm:residue-domain-binary}, but without requiring its particular recursive layouts. The proof constructs the stronger external-edge certificate for every starting residue.

Follow continuation children from the root until a leaf is reached. This gives a path $v_1,\ldots,v_k$; the disjoint blocks consisting of $v_i$ and its entire side subtree have orders $d_i=d(v_i)$. Allocate consecutive label intervals of these orders in this path order. Write $b_i$ for the first label of the $i$th interval. By induction on the order of the tree, every nonempty side subtree has the asserted access certificate, since it inherits both hypotheses. Consequently a block can be labeled with its spine vertex at either its left boundary $L_i=b_i$ or its right boundary $R_i=b_i+d_i-1$. In the first case apply the side subtree's access template to the interval starting at $b_i+1$, adjoining $b_i$ as the preceding label. In the second case apply the reflected construction, negating the labels and the external label. A singleton block has $L_i=R_i$ and requires no inner construction. These operations preserve the asserted prime support.

We now select boundary orientations along the path. Let the left orientation at block $i$ be called safe if $\gcd(b_i,d_i)=1$. We show that, with the external label $b_1-1$ already prescribed, the left orientation of every successive block is reachable, and that its right orientation is also reachable whenever its left orientation is not safe. Here reachability means that the prefix of blocks has been labeled with coprime joining edges of the required prime support, including the external edge.

Initially $L_1$ is reachable by a unit edge. If it is not safe then $d_1=p^i>1$ and $p\mid b_1$, so $\gcd(b_1-1,d_1)=1$; the right orientation is reachable using the difference $d_1$ to the external label.

Suppose the invariant holds at order $d=d_i$ and start $b=b_i$, and put $e=d_{i+1}$, $b'=b+d$. The next left orientation is reachable via $L\to L$, of difference $d$, if the present left orientation is safe; otherwise it is reachable via $R\to L$, of difference one. Suppose the next left orientation is not safe, so $e=q^j>1$ with $q\mid b'$. If the present right orientation is reachable, take $R\to R$, of difference $e$ from $b'-1$, which is coprime to $e$.

It remains to consider an unreachable present right orientation. Then the present left orientation is safe by the invariant. If $d=1$ the left and right orientations coincide, so this case cannot arise. If $d$ is a power of $q$, then $q\mid b'=b+d$ implies $q\mid b$, contradicting safety. Otherwise $d=p^i$ for a prime $p\ne q$. Safety gives $p\nmid b$; since $q\mid b+d$ and $q\nmid d$, also $q\nmid b$. Compatibility implies that every prime divisor of $d+e-1$ belongs to $\{p,q\}$. Thus $L\to R$, of difference $d+e-1$ from $b$, is coprime and has the requisite prime support. This reaches the next right orientation and finishes the induction.

Backtrack from a reachable final boundary to obtain one sequence of orientations. The external edge is included in the invariant, and the side subtree certificates verify all edges inside the blocks. The path edges were checked above. The disjoint block intervals partition the original interval, proving the access property. All reachability decisions depend only on the residue of the starting label modulo $M$ and the fixed orders. The reflected side templates likewise depend only on residues of their reflected starts. Thus for each residue one obtains a single offset vector, not just a labeling for one numerical start.

For the algorithm, compute subtree orders and process the tree bottom-up. A leaf has one possible block order $1$. A unary vertex admits order $1$ exactly when its child has an admissible designation. At a binary vertex test each of the two choices of side child: its subtree must have an admissible designation, its order plus one must be allowable, and the continuation subtree must admit a designation with first block order compatible with this order. Store the feasible first block orders (there are at most two) and witness choices. This is necessary and sufficient by the two local conditions, and backtracking fixes a designation. Allowable orders and prime-support masks for integers at most $|V(T)|$ can be precomputed in linear time for fixed $\mathcal P$, stripping primes in $\mathcal P$ or using the recurrence from $m/p$ when $p\mid m$; the compatibility sums $d+e-1$ do not exceed the tree order because successive blocks are disjoint. All local tests therefore have constant cost. For each starting residue the continuation paths partition the vertices; their two-state reachability tables, backtracking, and recursively applied side certificates take linear time in total, including the reflected offset placements. The constant number $M$ of residues gives the asserted complexity.
\end{proof}

\begin{corollary}[Six templates for recursively decorated binary trees]\label{cor:recursive-six}
Suppose a rooted binary tree has a designation as in Theorem~\ref{thm:recursive-mixed-prime} with every nonunit block order a power of two or three. Allow successive nonunit block orders of the same prime freely; between different primes allow every pair $(2^i,3^j)$ such that $2^i+3^j-1$ has no prime factor other than two or three, in either order. Singletons can separate any two blocks. Then $\tau(T)\le6$, including the external access property. In particular, if every designated side subtree has order at most three, the conclusion holds without any compatibility restrictions.
\end{corollary}
\begin{proof}
Apply Theorem~\ref{thm:recursive-mixed-prime} with $\mathcal P=\{2,3\}$. For side orders at most three the block orders are $1,2,3,4$. The only different-prime pairs of nonunit orders are $2,3$ and $4,3$, whose sums minus one are $4$ and $6$ respectively.
\end{proof}

\begin{corollary}[Testing all possible roots]\label{cor:recursive-mixed-unrooted}
For fixed $\mathcal P$ there is an $O_{\mathcal P}(n)$ arithmetic-operation test, on an unrooted subcubic tree of order $n$, for whether some rooting and designation meet the hypotheses of Theorem~\ref{thm:recursive-mixed-prime}. In the affirmative case the same template bound holds for the unrooted tree.
\end{corollary}
\begin{proof}
For each oriented edge $uv$ store the order and feasible first block orders of the component rooted at $v$ after deleting $uv$. Its children are the at most two other neighbors of $v$. The local bottom-up rule of the theorem computes the outgoing message from their incoming messages. Root the tree temporarily at any vertex, compute messages toward that root in postorder and the reverse messages in preorder. Each message uses at most two input messages and the precomputed prime-support masks. This gives all directed messages in linear time. Any root of a binary rooting must have degree at most two; at every such vertex apply the same local rule to the incoming component messages. The singleton is immediate. A successful candidate and the stored witnesses recover a designation by traversal. This is a test for the stated sufficient criterion, not a decision procedure for uniform primality itself.
\end{proof}

The theorem admits arbitrarily deep branching away from any chosen principal continuation path. For example, take any two previously certified rooted trees $U,V$, pad $U$ above its root by unary vertices to order $p^h-1$ for any sufficiently large $h$, and join this padded tree as a side child of a new binary vertex. As its continuation child use a new unary vertex with child $V$. The new block has order $p^h$, and the unary block gives a compatible transition to any first block of $V$. Iterating with $p$ chosen independently from $\{2,3\}$ yields six-template families with nested side subtrees of unbounded order, and with arbitrarily many vertices where the two descendant subtrees are both large. This is a recursive closure operation, rather than a condition on the number of leaves or the height.

The new transitions genuinely enlarge the earlier residue-domain recursion. Take the nine-vertex rooted tree consisting of a root with a side path of order two and a continuation child which itself has a leaf child and a child path of order four. The block word is $(3,2,1,1,1,1)$ and the different-prime transition $3,2$ is compatible. For starts $a\equiv1\pmod6$, place the first root at $a$, its side at $a+1,a+2$, the next branch at $a+4$, its leaf at $a+3$, and its remaining path at $a+5,\ldots,a+8$. The joining branch edge has difference four and all other edges are consecutive, including the edge to $a-1$. In contrast, with $\mathcal P=\{2,3\}$, at the first root the only supported choice of designated order in the binary rules of Theorem~\ref{thm:residue-domain-binary} is $3$ (the other is $7$). The fourth rule fails because $3\mid a-1$. The third would require state $F$ for the next branch at $a+3$, which is even. That branch has only the supported designated order $2$ (the other is $5$), so it has no $F$ state there under those rules. This shows the distinction even at the level of a single starting residue, without making a lower-bound claim for unrestricted templates.

Compatibility is sufficient, not claimed necessary for a tree to be uniformly prime. The smoothness test in its different-prime clause has a precise role: for $d=p^i,e=q^j$ with $p\ne q$, an extra prime $r\mid d+e-1$ outside $\{p,q\}$ allows CRT residues $b\equiv1\pmod p$, $b\equiv-d\pmod q$, $b\equiv0\pmod r$. At a first block with preceding-label access, $R$ is then unavailable, the next left orientation is not safe, and the proposed $L\to R$ edge is noncoprime. Hence the stronger two-state invariant cannot simply be asserted for arbitrary adjacent distinct-prime blocks. This is a limitation of the boundary construction, not an obstruction to other labelings.

The proof is entirely symbolic. The supplementary program \nolinkurl{verify_recursive_mixed_prime.py} independently tests the two-boundary recurrence on 109908 compatible word--residue pairs and checks 2457156 internal or external edges in the reconstructed templates of 361 recursively generated trees (including the nine-vertex example). These tests are not needed for the implication in the theorem.

\section{The exact two-template extremal number}\label{nav:sec:two-template}
\label{sec:two-template-extremal}
For $m\ge1$, write
\[
 F(m)=\sum_{\substack{j\ge0\\2^j<m}}(m-2^j),
\]
the number of edges in the dyadic distance graph on $m$ consecutive offsets. If $2^a\le m<2^{a+1}$, then $F(m)=(a+1)m-2^{a+1}+1$ (the formula includes the zero contribution at $2^a=m$).

\begin{theorem}\label{thm:two-template-extremal}
For $N\ge2$, put $m=\lfloor N/2\rfloor$. Then
\[
 E_2(N)=
 \begin{cases}
 N-1+F(m),&\text{if $N$ is even or $m$ is a power of two},\\
 N-2+F(m),&\text{otherwise}.
 \end{cases}
\]
In the first case the maximum is attained by a connected uniformly prime graph. In the second case the stated value is attained by a graph with one isolated vertex, and is also attained by a connected graph when $m-1$ is a power of two.
\end{theorem}
\begin{proof}
We first prove the upper bound $N-1+F(m)$. If $\tau(G)=1$, the linear-forest bound suffices. Otherwise Theorem~\ref{thm:template-support} gives a minimal cover with global support a single prime $p$. At most $N-1$ edge differences are one, and all other edge differences are powers of $p$.

If $p=2$, use the template for the starting parity with precisely $m$ odd labels. Any edge with even difference joins two odd labels, whose scaled offsets differ by a power of two. Thus at most $F(m)$ edges have differences greater than one.

If $p$ is odd, the two forbidden residue sets modulo $p$ are disjoint (otherwise there would be an uncovered residue). Choose a template whose forbidden residue set has size $f\le(p-1)/2$. Each edge of difference $p^j$ with $j\ge1$ has its smaller offset in one of those $f$ residues. Put $M=N-p^j$ and write $M=ap+b$, $0\le b<p$. There are at most $C_j=af+\min(f,b)$ such pairs, and
\[
 2C_j-M=(2f-p)a+2\min(f,b)-b\le f\le p^j-2^j.
\]
The last inequality holds for $p\ge3$ and $j\ge1$, since $p^j-2^j\ge p-2\ge(p-1)/2$. Therefore $C_j\le m-2^{j-1}$ whenever $p^j<N$. Summing these bounds, which correspond to a subset of the positive terms in $F(m)$, proves the upper bound also for odd $p$.

For even $N=2m$, start with the path on positions $0,\ldots,2m-1$ and add edges between its even positions $2i,2j$ whenever $|i-j|$ is a power of two. This adds exactly $F(m)$ edges. The identity offset template works for odd starts, and reflection of the offsets works for even starts; all added edges join odd labels and have power-of-two differences. Thus the connected graph attains the upper bound.

For odd $N=2m+1$, define $H_m$ to be the path on positions $0,\ldots,2m$ with additional edges between positions $2i+1$ and $2j+1$ whenever $|i-j|$ is a power of two, for $0\le i,j<m$. Call these $m$ odd positions the centers. They are joined in order along the original path by $m-1$ intermediate vertices, called bridges, with a leaf at each end. The graph has $N-1+F(m)$ edges. The identity template works for even starts. If $m$ is a power of two, for odd starts give the centers in order offsets $0,2,\ldots,2m-2$, the bridges offsets $1,3,\ldots,2m-3$, the leaf at the last center offset $2m-1$, and the leaf at the first center offset $2m$. All path edges have difference one except the edge to the latter leaf, whose two odd labels differ by $2m$, a power of two. The additional center edges remain coprime. Hence the upper bound is attained by $H_m$ in this case too.

It remains to show that equality in the upper bound is impossible if $N=2m+1$ and $m$ is not a power of two. Here $m\ge3$. If the global support prime $p$ is odd, set $J=\lfloor\log_2(2m)\rfloor\ge2$. Then $p^J\ge3^J\ge2^{J+1}>2m$, so the term $m-2^{J-1}>0$ in $F(m)$ cannot occur in the sum for odd $p$. Thus equality is impossible for odd $p$.

For $p=2$, equality forces all $N-1$ consecutive-offset edges and all dyadic edges among the odd offsets in the even-start template. Thus $G$ is isomorphic to $H_m$. We show that $H_m$ cannot admit an odd-start parity template unless $m$ is a power of two.

Every center of $H_m$ has degree at least three, since $m\ge2$ and each center has two path neighbors and at least one additional center neighbor. In an odd-start template, an even label can have only consecutive neighbors; therefore every center must receive an odd label. Write the $m+1$ odd labels as $a+2i$ for $0\le i\le m$; let $h$ be the index of the unique odd label not assigned to a center. All other auxiliary vertices (bridges and leaves) receive even labels. An even bridge must be adjacent to its two center neighbors by differences one, so it corresponds to a pair of consecutive numerical center indices. An even leaf likewise has a center neighbor at distance one. Reflecting the numerical order if necessary is permitted, because all differences and label parities are preserved.

If the unused odd label is given to a leaf, all $m-1$ bridges are even. Their pairs of center indices are distinct and connect all centers in a path, so the centers must form a consecutive numerical run of length $m$. By reflection suppose $h=m$. The unique even label outside the bridge gaps lies immediately after the last numerical center, so the even leaf is at that center and the odd leaf at the opposite end, of numerical index zero. The odd leaf and its center neighbor then differ by $2m$, which must be a power of two.

If the unused odd label is given to a bridge and $0<h<m$, the numerical centers form two consecutive runs, $[0,h-1]$ and $[h+1,m]$. There are exactly $m-2$ adjacent numerical pairs within them, so the $m-2$ even bridges occupy all these gaps. The two remaining even labels, on either side of $a+2h$, must be the endpoint leaves, with center neighbors of indices $h-1$ and $h+1$, respectively. The unique odd bridge must connect the other two ends of the runs, of indices zero and $m$, because deleting that bridge from the original center path splits it into the two runs. Its two center neighbors are adjacent in the additional center graph (they are consecutive centers in the original path), and hence their difference $2m$ must be a power of two.

Finally, if the unused odd label is given to a bridge and $h$ is an endpoint, assume by reflection that $h=m$. The $m$ centers occupy the run $[0,m-1]$. Exactly one interior gap, between some $g$ and $g+1$, is not occupied by an even bridge. The other even label available for a leaf is the exterior label immediately after center index $m-1$. Thus one endpoint of the original center path has numerical index $m-1$, and its other endpoint, which belongs to the other run after deletion of the odd bridge, has index $g$. The even bridges join the two runs $[0,g]$ and $[g+1,m-1]$ internally, and the odd bridge connects their other ends, of indices zero and $g+1$. Its label $a+2m$ differs from the center label of index zero by $2m$. This again must be a power of two. These arguments cover all locations of the unique odd auxiliary label, proving necessity.

Since $m$ is not a power of two, equality is impossible, so $E_2(N)\le N-2+F(m)$. Take the preceding connected extremal graph on $2m$ vertices and adjoin one isolated vertex. For each starting parity use the corresponding $2m$-vertex template on the first $2m$ labels and give the isolated vertex the final label. This attains the asserted unrestricted bound with at most two templates.

If $m-1$ is a power of two, a connected construction attaining this same bound is obtained from $H_m$ by deleting the edge between its first center and its first bridge, retaining the latter's edge to the second center. The additional center graph contains the path connecting all centers, so the graph remains connected. For even starts use the identity template. For odd starts assign the centers in order offsets $0,2,\ldots,2m-2$, assign the first bridge offset $2m$, and assign every other bridge the odd offset between its two consecutive center offsets. Assign the leaf at the first center offset $1$ and the leaf at the last center offset $2m-1$. This uses each offset exactly once. The first bridge's remaining edge joins two odd labels differing by $2(m-1)$, a power of two, and all other auxiliary edges have difference one. The center edges retain odd endpoints and power-of-two differences. Thus this connected graph has a covering pair of templates and attains $N-2+F(m)$.
\end{proof}

\begin{figure}[!htbp]
\centering
\begin{tikzpicture}[x=1cm,y=1cm,font=\small,dot/.style={circle,fill=black,inner sep=2pt},core/.style={circle,fill=blue!65!black,inner sep=2.7pt},leaf/.style={circle,fill=black!65,inner sep=1.8pt},term/.style={circle,fill=teal!70!black,inner sep=2.8pt},num/.style={circle,draw,fill=white,inner sep=1.5pt,minimum size=5.5mm},numblue/.style={num,draw=blue!70!black,fill=blue!9},numred/.style={num,draw=red!65!black,fill=red!8},boxnode/.style={rectangle,rounded corners=2pt,draw,fill=white,inner sep=3pt},blue/.style={blue!65!black,semithick},light/.style={black!60},red/.style={red!65!black,semithick}]
\coordinate (e0) at (0.000,2.050);
\coordinate (e1) at (0.780,2.050);
\coordinate (e2) at (1.560,2.050);
\coordinate (e3) at (2.340,2.050);
\coordinate (e4) at (3.120,2.050);
\coordinate (e5) at (3.900,2.050);
\coordinate (e6) at (4.680,2.050);
\coordinate (e7) at (5.460,2.050);
\coordinate (o0) at (0.000,0.000);
\coordinate (o1) at (0.780,0.000);
\coordinate (o2) at (1.560,0.000);
\coordinate (o3) at (2.340,0.000);
\coordinate (o4) at (3.120,0.000);
\coordinate (o5) at (3.900,0.000);
\coordinate (o6) at (4.680,0.000);
\coordinate (o7) at (5.460,0.000);
\coordinate (o8) at (6.240,0.000);
\coordinate (r0) at (0.000,-2.050);
\coordinate (r1) at (0.780,-2.050);
\coordinate (r2) at (1.560,-2.050);
\coordinate (r3) at (2.340,-2.050);
\coordinate (r4) at (3.120,-2.050);
\coordinate (r5) at (3.900,-2.050);
\coordinate (r6) at (4.680,-2.050);
\draw (e0)--(e1);
\draw (e1)--(e2);
\draw (e2)--(e3);
\draw (e3)--(e4);
\draw (e4)--(e5);
\draw (e5)--(e6);
\draw (e6)--(e7);
\draw[blue] (e0) to[bend left=55] (e2);
\draw[blue] (e0) to[bend left=47] (e4);
\draw[blue] (e2) to[bend left=55] (e4);
\draw[blue] (e2) to[bend left=47] (e6);
\draw[blue] (e4) to[bend left=55] (e6);
\draw (o0)--(o1);
\draw (o1)--(o2);
\draw (o2)--(o3);
\draw (o3)--(o4);
\draw (o4)--(o5);
\draw (o5)--(o6);
\draw (o6)--(o7);
\draw (o7)--(o8);
\draw[blue] (o1) to[bend left=55] (o3);
\draw[blue] (o1) to[bend left=47] (o5);
\draw[blue] (o3) to[bend left=55] (o5);
\draw[blue] (o3) to[bend left=47] (o7);
\draw[blue] (o5) to[bend left=55] (o7);
\draw (r0)--(r1);
\draw (r2)--(r3);
\draw (r3)--(r4);
\draw (r4)--(r5);
\draw (r5)--(r6);
\draw[blue] (r1) to[bend left=55] (r3);
\draw[blue] (r1) to[bend left=47] (r5);
\draw[blue] (r3) to[bend left=55] (r5);
\node[numblue] at (e0) {0};
\node[num] at (e1) {1};
\node[numblue] at (e2) {2};
\node[num] at (e3) {3};
\node[numblue] at (e4) {4};
\node[num] at (e5) {5};
\node[numblue] at (e6) {6};
\node[num] at (e7) {7};
\node[num] at (o0) {0};
\node[numblue] at (o1) {1};
\node[num] at (o2) {2};
\node[numblue] at (o3) {3};
\node[num] at (o4) {4};
\node[numblue] at (o5) {5};
\node[num] at (o6) {6};
\node[numblue] at (o7) {7};
\node[num] at (o8) {8};
\node[num] at (r0) {0};
\node[numblue] at (r1) {1};
\node[num] at (r2) {2};
\node[numblue] at (r3) {3};
\node[num] at (r4) {4};
\node[numblue] at (r5) {5};
\node[num] at (r6) {6};
\node at (7.200,2.050) {$N=8$};
\node at (7.200,0.000) {$N=9$};
\node at (7.200,-2.050) {$N=7$};
\end{tikzpicture}
\caption[Extremal two-template graphs]{The extremal constructions: even order $N=8$; odd order $N=9$ with $m=4$; and the modified connected odd-order graph for $N=7$ with $m=3$. Blue chords join center offsets at dyadic differences after scaling by two. The deleted edge in the last row is not drawn.}
\label{fig:two-template-extremal-graphs}
\end{figure}
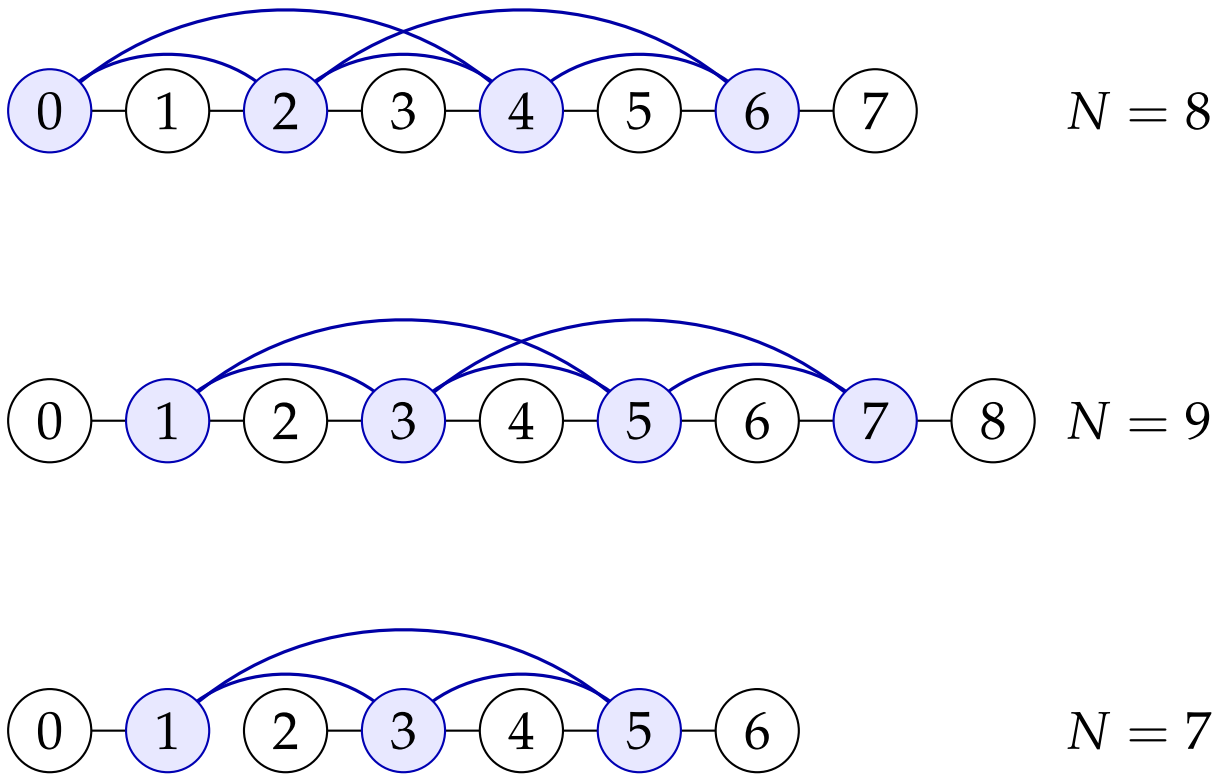

\section{The connected nonbipartite coefficient for every fixed budget}
\label{sec:connect499}

We return to the optimization defining $\gamma_h$ in Theorem~\ref{thm:template-nonbip-leading}. The difficulty in connecting its construction is that the dense components can occupy different residue patterns in different templates. We give each component a separate path whose first offset is fixed and whose last offset can vary. A second path uses the unused offsets in increasing order.

\begin{lemma}[Separated product residues]\label{lem:separate499}
Fix $h\ge2$ and an admissible array for $\gamma_h$. Write
\[
 B=\prod_{j=1}^{h-1}p_j,\qquad
 a=\min_{1\le i\le h}\prod_{j=1}^{h-1}f_{j,i}.
\]
For each $i$ one can select $a$ distinct residues modulo $B$ with no two differing by $\pm1$ modulo $B$, such that at each $p_j$ the projections for different $i$ are disjoint.
\end{lemma}
\begin{proof}
For each $i$ choose a coordinate with $f_{j,i}\le(p_j-1)/2$ if possible. If none exists, reduce its first size to $(p_1-1)/2$ and choose that coordinate. Indeed, before reduction every other column has size at most $p_j-f_{j,i}\le(p_j-1)/2$ at every coordinate. Thus at most one column $i$ needs reduction. Its new sizes satisfy
\[
 f'_{j,i}\ge (p_j-1)/2\ge f_{j,c}\qquad(c\ne i)
\]
in every row. Before reduction the product in column $i$ strictly exceeded every other column product, so a minimizing column remains unchanged and the new minimum is still $a$. Row sums have not increased.

At each prime list the residues as $0,2,4,\ldots,2(p_j-1)$ modulo $p_j$ and allocate disjoint consecutive segments of the resulting list with the indicated sizes. In a segment of length at most $(p_j-1)/2$ any positive difference of the unreduced representatives is even and at most $p_j-3$, hence cannot be $\pm1$ modulo $p_j$. Select any $a$ elements of each Chinese remainder product. Its chosen coordinate rules out consecutive residues, including across zero.
\end{proof}

\begin{theorem}[Connectivity preserves the nonbipartite leading coefficient]\label{thm:connect499}
For every fixed $k\ge2$ and $h=\lfloor k/2\rfloor$,
\[
 \boxed{E_k^{\rm nb,conn}(N)=\gamma_h N(\log N)^h+
 O_k\bigl(N(1+\log N)^{h-1}\bigr).}
\]
The same formula holds for connected graphs having no balanced proper two-coloring. The lower construction has template complexity exactly $2h$ for all sufficiently large $N$.
\end{theorem}
\begin{proof}
The upper bounds follow from Theorem~\ref{thm:template-nonbip-leading}. For $h=1$ use Corollary~\ref{cor:template-nonbip-connected}, noting that a single template permits only unit differences. For $h\ge2$ choose an optimizing array and the residues $r_{i,l}$ of Lemma~\ref{lem:separate499}, $1\le l\le a$. Put $S=\{p_1,\ldots,p_{h-1}\}$. Fix powers of two $P>B$ and $Q>aP$. For $M=\lfloor N/2\rfloor$ let
\[
 m=\left\lfloor\frac{M-Q-aP}{B}\right\rfloor .
\]
For the construction it suffices that $N\ge 2(Q+aP+3B)$, which gives $m\ge3$. Write $M=Q+aP+mB+t$ with $0\le t<B$.

\emph{One graph on $M$ vertices.}
Take $a$ components with vertices $(l,b)$ for $0\le b<m$, using all edges within each component whose positive index differences have prime factors in $S\cup\{2\}$. Consecutive indices are joined and indices $0,1,2$ form a triangle. Take also $a$ disjoint paths of order $P$, one for each $l$, and a final path of order
\[
 M-aP-am=Q+(B-a)m+t\ge Q,
\]
since $a\le B$. Join the first vertices of the $P$-vertex paths in order and join the last of these first vertices to the first vertex of the final path. Join the last vertex of path $l$ to $(l,0)$. The graph is now connected and independent of $i$.

\emph{Offset assignments ignoring the prime two.}
For each $i,l$ choose the unique $u_{i,l}\in[1,B]$ for which
\[
 x_{i,l}=Q+(l-1)P+u_{i,l}\equiv r_{i,l}\pmod B .
\]
Assign $(l,b)$ offset $x_{i,l}+bB$. These offsets are distinct, greater than $aP$, and at most $Q+aP-1+(m-1)B\le M-1-B$. No two are consecutive by the lemma and $B\ge3$.

On path $l$ use the interval $(l-1)P+[0,P-1]$, starting at its minimum and ending at $(l-1)P+u_{i,l}$, with steps of absolute size one or two by Lemma~\ref{lem:flexible-endpoint}. Its edge to $(l,0)$ has difference $Q$. The final path takes all remaining offsets in increasing order. It starts at $aP$, ends at $M-1$, and skips only isolated offsets, so its steps have size one or two. The edges between first vertices have difference $P$. This accounts for every vertex and every joining edge.

\emph{Restoring parity.}
Attach one leaf to each of the $M$ vertices. For each of the two starting parities give an old vertex of offset $z$ the offset $2z+\epsilon$ making its actual label odd, and its leaf the other offset of that pair. If $N$ is odd add a leaf at the last vertex of the final path with offset $2M$. Its difference is $2-\epsilon$, and the old endpoint has odd label.

Old edges outside the dense components now have power-of-two differences and odd endpoints. Within a component the differences are $2B|b-b'|$. For fixed parity and any $p_j$, a conflict requires the starting label plus $2r_{i,l}+\epsilon$ to vanish modulo $p_j$. Since two is invertible and the projections are disjoint across $i$, this excludes at most one index $i$ per prime. The $h-1$ primes cannot exclude all $h$ assignments. These $2h$ templates therefore cover all starts.

\emph{Count.}
Write $e=N-2M$ and let $W(m)$ be the sum of $m-d$ over $1\le d<m$ with every prime factor of $d$ in $S\cup\{2\}$, including $d=1$. The paths contribute $M-am-(a+1)$ edges, the joins contribute $2a$, and the leaves contribute $M+e$. Thus the exact edge count is
\[
 aW(m)+2M-am+a-1+e.
\]
Only $O(N)$ edges lie outside the components. By~\eqref{eq:template-weighted-smooth} the components contribute
\[
 \frac{am(\log m)^h}{h!\log2\prod_{j=1}^{h-1}\log p_j}
 +O_k\bigl(m(1+\log m)^{h-1}\bigr).
\]
Since $m=N/(2B)+O_k(1)$, this gives exactly the coefficient $\gamma_h$. The triangles exclude every proper two-coloring. A cover with at most $2h-1$ templates would contradict Theorem~\ref{thm:template-nonbip-leading} at that budget for large $N$, proving exact complexity.
\end{proof}

\begin{corollary}[Private starts of the connected construction]\label{cor:private500}
For any admissible array with $h\ge2$ and $m\ge3$ in the construction of Theorem~\ref{thm:connect499}, put
\[
 g_{j,c}=\bigl|\{r_{c,l}\bmod p_j:1\le l\le a\}\bigr|,
 \qquad G_i=(g_{j,c})_{1\le j\le h-1,\,c\in[h]\setminus\{i\}}.
\]
Among the displayed $2h$ templates, the number of start classes modulo $2B$ on which $(i,\epsilon)$ alone succeeds is
\[
 \operatorname{per}(G_i)=\sum_{\sigma}\prod_{j=1}^{h-1}g_{j,\sigma(j)}
 \ \ge\ (h-1)!,
\]
where $\sigma$ ranges over bijections from $[h-1]$ onto $[h]\setminus\{i\}$. Hence the displayed cover is inclusion-minimal.
\end{corollary}
\begin{proof}
A start $s$ must have $s+\epsilon$ odd, since otherwise adjacent old vertices both receive even labels. This parity excludes every template with the other choice of $\epsilon$. For the chosen parity, prime $p_j$ excludes column $c$ exactly when
\[
 s\equiv-2r_{c,l}-\epsilon\pmod{p_j}
 \quad\text{for some }l.
\]
Necessity follows from the edge differences above. For sufficiency the edge from $(l,0)$ to $(l,1)$ witnesses the conflict. Thus there are exactly $g_{j,c}$ choices, counting only distinct projections actually used. At each prime these sets are disjoint across columns.

For $i$ alone to survive, the $h-1$ primes must exclude all $h-1$ other columns, hence each excludes a different one. Conversely each such bijection leaves precisely $i$. For a fixed bijection the Chinese remainder theorem combines the chosen residues and the prescribed parity into exactly the indicated product of classes modulo $2B$. Different bijections give disjoint classes, each with positive representatives. Every entry is positive, giving the lower bound.
\end{proof}

Private starts prevent deletion from this cover. The assertion that no smaller cover of any kind exists for sufficiently large $N$ uses the edge bound in Theorem~\ref{thm:connect499}.

The accompanying program \texttt{anc/connect499/check.py} tests the construction on finite arrays by verifying the common graph, offset bijections, and coverage of the starting residues. The independent program \texttt{anc/connect500/independent.py} checks residue separation on $63\,919$ arrays and tests the construction at 68 orders, including both parities of $N$. It compares private-start counts with the permanent formula for $h\ge2$. These tests do not certify optimization. The proof works for every admissible array before optimization.

\renewcommand{\partroadmap}{%
\label{nav:part:recognition}\label{nav:part:random}\label{nav:part:questions}
  \begin{minipage}{0.83\textwidth}
  \centering
  {\small\sffamily\bfseries\color{CoverTeal} Chapters in this part\par}
  \vspace{8pt}
  \renewcommand{\arraystretch}{1.02}
  \begin{tabular}{@{}>{\color{CoverTeal}\bfseries}r p{0.70\textwidth}@{}}
\ref{nav:chap:recognition-random} & \hyperref[nav:chap:recognition-random]{Recognition, probability and enumeration} \\[3pt]
\ref{nav:chap:questions} & \hyperref[nav:chap:questions]{Conclusion} \\[3pt]
  \end{tabular}
  \end{minipage}}
\part{Recognition, probability and conclusion}

\chapter{Recognition, probability and enumeration}\label{nav:chap:recognition-random}

\section{Finite recognition and complexity}\label{nav:sec:recognition}
The finite periodicity criterion (Theorem~\ref{uni:thm:period}) gives a recognition algorithm by enumerating starting residues and vertex permutations. For a specified collection of templates, however, the period can be avoided entirely by a dynamic program on subsets of the templates.

\begin{theorem}[Subset verification of template covers]\label{thm:subset-template-check}
Let $G$ have order $N$, and suppose $k\ge1$ offset templates $s_1,\ldots,s_k$ are given. Write $S$ for the union of their prime supports and $R_p(s_i)$ for the forbidden residue sets of Section~\ref{nav:sec:prime-support}. Whether they cover every positive start can be decided, after constructing their forbidden residue sets, using at most
\[
 O\left(2^k\left(1+\sum_{p\in S}p\right)\right)
\]
set-union transitions and $O(2^k)$ Boolean working storage for the decision transition states. If the templates fail to cover every start, a witnessing vector of residues can also be recovered using $O(|S|2^k)$ predecessor entries.
\end{theorem}
\begin{proof}
For a prime $p\in S$ and $x\in\{0,\ldots,p-1\}$ put
\[
 B_p(x)=\{i\in\{1,\ldots,k\}:x\in R_p(s_i)\}.
\]
Enumerate $S=\{p_1,\ldots,p_t\}$ and define families of subsets of $\{1,\ldots,k\}$ by
\[
 \mathcal F_0=\{\varnothing\},\qquad
 \mathcal F_j=\{U\cup B_{p_j}(x): U\in\mathcal F_{j-1},\ 0\le x<p_j\}.
\]
Induction shows that $\mathcal F_j$ consists exactly of the sets of templates invalidated by at least one of the first $j$ primes, as their residues vary independently. Thus the full set $\{1,\ldots,k\}$ belongs to $\mathcal F_t$ if and only if a vector of residues simultaneously invalidates every template. By the Chinese remainder theorem such a vector is realized as $(-a\bmod p)_{p\in S}$ for a positive integer $a$. Therefore the templates cover every start precisely when the full set is absent from $\mathcal F_t$.

Store each family by a Boolean array indexed by the $2^k$ subsets; the transition for prime $p_j$ requires at most $2^k p_j$ unions. Only the previous and current arrays need be kept for the decision problem. If a witness is required, store a predecessor subset and associated residue with each reachable state at each stage, and backtrack from the full set. This uses $O(t2^k)$ additional predecessor entries. The empty support case is included, since $\mathcal F_0$ does not contain the full set for $k\ge1$.
\end{proof}

\begin{corollary}[Complexity upper bounds for recognition]\label{cor:recognition-complexity}
With graphs given explicitly (for instance by an adjacency matrix or adjacency lists including all vertices), for each fixed $k$, the decision problem $\tau(G)\le k$ belongs to the class $\mathsf{NP}$. In fact, a proposed family of at most $k$ templates can be checked in time polynomial in $N$ times a function of $k$. Unrestricted uniform-prime recognition belongs to $\Pi_2^{\mathsf P}\cap\mathsf{PSPACE}$; its complement belongs to $\Sigma_2^{\mathsf P}$. The problem of deciding whether a graph has a coprime labeling on a specified interval (with its starting integer encoded in binary) belongs to $\mathsf{NP}$. The case $\tau(G)\le1$ belongs to $\mathsf P$.
\end{corollary}
\begin{proof}
A certificate for $\tau(G)\le k$ consists of at most $k$ permutations of $N$ offsets. Its bit length is $O(kN\log(2N))$. Construct the forbidden sets by factoring the positive edge differences, all less than $N$, which can be done in polynomial time in $N$ and $k$ (trial division already suffices). Since all supporting primes are less than $N$, their sum is less than $N^2$. Theorem~\ref{thm:subset-template-check} verifies coverage using at most $O(2^kN^2)$ set-union transitions, each implementable with $O(k)$ bit operations. Thus for fixed $k$ verification is polynomial time. For the unrestricted problem, quantify universally over vectors of residues modulo primes less than $N$, and existentially over a vertex permutation of the $N$ offsets. Both descriptions have polynomial length in $N$. For each vector and permutation, the condition that no prime divides both endpoint labels on an edge is checkable in polynomial time using the residues and differences. The finite periodicity criterion and Chinese remainder theorem show that this universal--existential predicate is exactly uniform primality. Invalid encodings of residue vectors can be accepted automatically in the predicate. This proves the $\Pi_2^{\mathsf P}$ assertion and, by complementation, the $\Sigma_2^{\mathsf P}$ assertion. Polynomial space also follows by enumerating the residue vectors and the label permutations serially, retaining only polynomially many bits at a time. For a specified positive starting integer a single permutation is a polynomial-length certificate, and its gcd tests are computable in time polynomial in the binary input length. Finally, if $N=1$ the sole vertex has a single universal template. For $N\ge2$, Proposition~\ref{uni:prop:template-one} reduces $\tau(G)\le1$ to recognizing a linear forest, which can be done in polynomial time.
\end{proof}

The global prime-support theorem further shows that, when looking for a cover of size at most $k$, it is sufficient to search collections supported on at most $k-1$ primes. The subset verification algorithm is a verification procedure for a supplied family, not a polynomial-time method to find such a family. In particular, Theorem~\ref{thm:template-double-log-density} gives $\exp(N^{1+o(1)})$ as the maximum of the minimum output size even for connected bipartite instances. 

\subsection{Hardness of verifying and selecting supplied covers}

The verification problem of Theorem~\ref{thm:subset-template-check} is distinct from finding templates or recognizing their underlying graph. We show that even on a path, supplied templates can encode general finite-domain clauses. The number of supporting primes per individual template has a sharp complexity threshold.

\begin{lemma}[Realization of finite-domain clauses by path templates]\label{lem:path-clause-realization}
Let $x_1,\ldots,x_v$ have finite nonempty explicitly specified domains $D_i$, and let $F$ be a finite collection of clauses of the form
\[
 \bigvee_{i\in J}(x_i\in A_i),\qquad A_i\subseteq D_i,
\]
where each clause contains at most one term for each variable. There is a path $P_N$ and a polynomial-time constructible template $s_C$ for each clause $C\in F$ with the following properties:
\begin{enumerate}
\item Every edge difference in every template is one or a prime $p_i\ge5$ associated with variable $x_i$. The primes are distinct, and the support of $s_C$ is contained in the variables of $C$.
\item Under a fixed surjective map from vectors of starting residues modulo these primes to assignments of the variables, $s_C$ is invalid precisely at assignments satisfying $C$.
\item For every subcollection $F'\subseteq F$, the corresponding templates cover all positive starts if and only if $F'$ is unsatisfiable.
\end{enumerate}
For domains of bounded cardinality one can take $N=O(v^3\log^2(2v))$ independently of the number of clauses.
\end{lemma}
\begin{proof}
Choose distinct odd primes $p_i\ge\max(5,2|D_i|)$, of size polynomial in the total explicitly listed domain sizes. For instance take the first $v$ primes above $\max_i(5,2|D_i|)$; the prime number theorem and trial division give the required polynomial bound and deterministic construction. Partition $\{0,\ldots,p_i-1\}$ into consecutive intervals indexed by $D_i$, each of length at least two (use length two except possibly for the last). Denote the interval for $d\in D_i$ by $I_{i,d}$. Within each interval take every consecutive pair of residues $\{r,r+1\}$ contained in it. Their union is the entire interval.

For every such pair allocate one slot in a sufficiently long path whose vertices have natural offsets $0,\ldots,N-1$. The slot consists of positions $b,b+1,\ldots,b+p_i-1$ with $b-1\equiv r\pmod{p_i}$ and with two neighboring positions $b-1,b+p_i$ reserved. Allocate the slots successively, choosing each $b$ minimally subject to its congruence and disjointness of the enlarged intervals $[b-1,b+p_i]$ in increasing order. Each slot and the necessary gap cost $O(p_i)$ positions; there are at most $p_i$ slots per variable. Thus $N=O(\sum_i p_i^2)$, which is polynomial in the explicit input; with bounded domains, the prime number theorem gives $p_i=O(v\log(2v))$ uniformly.

A template will be obtained by reversing the natural offsets inside some slots and leaving all other offsets unchanged. A reversed slot still has unit edge differences internally. The only changed boundary differences are between offsets $b-1$ and $b+p_i-1$, and between offsets $b$ and $b+p_i$, both of size $p_i$. Their forbidden residues are exactly $r$ and $r+1$ modulo $p_i$. Unreversed slots and edges outside slots have difference one, and disjointness of enlarged intervals ensures no other changed differences. The choice of reversals therefore realizes the union of their prescribed consecutive pairs at each prime, without any other nonempty forbidden residue set.

For clause $C=\bigvee_{i\in J}(x_i\in A_i)$, reverse precisely the slots associated with pairs in $I_{i,d}$ for $i\in J$ and $d\in A_i$. At $p_i$ the forbidden residue set of $s_C$ is then $\bigcup_{d\in A_i}I_{i,d}$ (empty at all other primes). For a start $a$, read the assignment $x_i=d$ when $-a\bmod p_i\in I_{i,d}$. Each domain value has a nonempty interval, and CRT realizes every assignment at a positive start. The invalidity criterion of Definition~\ref{def:prime-support} is precisely the truth of the clause. Simultaneous invalidity of any chosen family of rows is thus equivalent to simultaneous satisfaction of its clauses. This gives the subcollection equivalence, including an empty subcollection.
\end{proof}

\begin{theorem}[Exact support threshold for supplied-cover verification]\label{thm:path-cover-coNP}
Testing whether a supplied family of offset templates covers all starts is $\mathsf{coNP}$-complete, even for paths and with at most two supporting primes per template. All supporting primes in the hard instances may be odd and at least five. When each supplied template has at most one supporting prime, coverage can instead be decided in polynomial time.
\end{theorem}
\begin{proof}
A certificate of noncoverage is a vector of residues modulo the supporting primes, checked against the given forbidden sets. Its length and verification time are polynomial in the explicit input. CRT assures that a vector invalidating all templates is realized at a positive start. This proves $\mathsf{coNP}$ membership.

For hardness start with a Boolean 3-CNF formula, and suppose each clause is nonempty (an empty clause is an immediate unsatisfiable instance). Repeat literals of shorter clauses to obtain three literal positions $\ell_{C,0},\ell_{C,1},\ell_{C,2}$ per clause $C$. Add one private variable $y_C\in\{0,1,2\}$ and replace that clause by the three clauses
\[
 (y_C\ne j)\ \lor\ \ell_{C,j},\qquad j=0,1,2.
\]
For any Boolean assignment, the new three clauses can be satisfied by choosing $y_C$ if and only if at least one literal of $C$ is true: the clause indexed by $y_C$ requires exactly that literal, while the other two hold automatically. All selector variables are private to their own clauses. Thus the replacement preserves satisfiability, and gives finite-domain clauses on at most two variables. Apply Lemma~\ref{lem:path-clause-realization}. The supplied templates cover all starts if and only if the original formula is unsatisfiable. This is a polynomial reduction from 3-CNF unsatisfiability.

For the tractable assertion, if a template has empty support then it is always valid. Otherwise group templates by their unique supporting prime $p$. A residue simultaneously invalidates all members of the group precisely if it belongs to the intersection of their forbidden residue sets. Since CRT realizes every independent choice across distinct primes, the full family is a cover if and only if at least one of these intersections is empty. Direct intersection tests have polynomial cost.
\end{proof}

\begin{corollary}[Conditional exponential lower bound]\label{cor:path-cover-eth}
Assuming the Exponential Time Hypothesis (ETH), supplied-cover verification for paths with at most two supporting primes per template cannot be done in $2^{o(K)}\operatorname{poly}(N,K)$ time, where $K$ is the number of supplied templates and $N$ is the path order.
\end{corollary}
\begin{proof}
The sparsification lemma of Impagliazzo, Paturi and Zane~\cite{ImpagliazzoPaturiZane2001} implies that ETH rules out subexponential-in-$v$ algorithms for 3-SAT on $v$ variables and $O(v)$ clauses. For such an instance the preceding construction has $K=3|F|=O(v)$ templates, and its path order is polynomial in $v$ because the total number of variables including selectors is $O(v)$ and all domains have size at most three. The proposed faster verification would decide sparse 3-SAT (by complementing its answer) in $2^{o(v)}\operatorname{poly}(v)$ time, contrary to ETH. This matches the single-exponential dependence on template count of Theorem~\ref{thm:subset-template-check} in the sense of excluding subexponential dependence, without asserting an optimal exponential base.
\end{proof}

\begin{theorem}[Exact complexity threshold for selecting a supplied subcover]\label{thm:path-subcover-complexity}
Given explicit offset templates and a budget $k$, deciding whether some subcollection of at most $k$ covers every start is $\Sigma_2^{\mathsf P}$-complete, even for paths and at most two supporting primes per template. With at most one supporting prime per template it is $\mathsf{NP}$-complete, even when all nonempty supports equal the same prime.
\end{theorem}
\begin{proof}
The general membership assertion follows by existentially selecting a subcollection of at most $k$ rows, then universally quantifying over the polynomial-length residue vectors and checking that at least one selected row is valid. The one-prime-per-template restriction is in $\mathsf{NP}$ by the polynomial verification assertion of Theorem~\ref{thm:path-cover-coNP}.

For the first hardness assertion, the problem of finding an unsatisfiable subformula of at most $k$ clauses is $\Sigma_2^{\mathsf P}$-hard even for clauses of size at most three, by de Haan, Kanj and Szeider~\cite[Proposition 3.13]{deHaanKanjSzeider2017}. Apply the three-clause selector construction in the proof of Theorem~\ref{thm:path-cover-coNP}, with a private $y_C$ for each original clause $C$. For any chosen subcollection of the new clauses, call a gadget complete if all three of its clauses are selected. If a gadget is incomplete, choose its selector at a missing position; then every selected clause of that gadget is true regardless of the Boolean variables. A complete gadget enforces exactly the original clause. Thus the selected clauses are unsatisfiable if and only if the original clauses of the complete gadgets are unsatisfiable. The new formula has an unsatisfiable subset of size at most $3k$ if and only if the original formula has an unsatisfiable subset of size at most $k$. This equivalence also covers repetitions among the three literal positions, and the presence of an original empty clause can be handled directly before reduction. Applying Lemma~\ref{lem:path-clause-realization} now preserves the selection budget $3k$, with at most two supporting primes per template.

For the second hardness assertion, reduce from the classical set cover problem. Take one variable with domain the explicitly listed ground set $D$. For each candidate set $B\subseteq D$ use the unary clause $(x\in D\setminus B)$. Simultaneous satisfaction of the selected clauses means that the assignment lies outside the union of the corresponding sets $B$. Thus a selected conjunction is unsatisfiable exactly when the selected sets cover $D$. Lemma~\ref{lem:path-clause-realization} realizes these unary clauses with one prime, and preserves the budget $k$ exactly. The path order is polynomial in $|D|$ by the same slot estimate. The reduction can be restricted to nonempty ground sets and nonempty proper candidate sets, since full candidate sets and empty sets are immediate or dispensable cases. This proves the stated $\mathsf{NP}$-hardness.
\end{proof}

These hardness results are for supplied template families, not for deciding whether the underlying graph is uniformly prime or has a cover of a given size when arbitrary new templates may be used. Every path used in the reductions is uniformly prime and has template complexity one. The source hardness results are classical; the point of the realization lemma is that the arithmetic restrictions of actual offset permutations of a single path still permit those reductions.

\section{Probabilistic constructions and enumeration}\label{nav:sec:random}
The prime-separation constructions in Part~\ref{nav:part:extremal}, the simultaneous sieve and concentration argument of Lemma~\ref{lem:sharp-separation}, and the selection lemmas in Part~\ref{nav:part:arithmetic} use probabilistic arguments. The grouped-prime constructions also give direct enumeration and random-graph consequences by the spanning-subgraph principle.

\begin{definition}[Labeled enumeration functions]\label{def:enumeration}
For $N\ge1$, let $U(N)$ count uniformly prime simple graphs on the fixed labeled vertex set $[N]=\{1,\ldots,N\}$. Let $U^{\rm bip,conn}(N)$ count the connected bipartite graphs in that family. These counts distinguish different edge sets on $[N]$, even when the corresponding abstract graphs are isomorphic.
\end{definition}

\begin{theorem}[Finite enumeration upper bound]\label{thm:up-count}
For $N\ge3$,
\[
 U^{\rm bip,conn}(N)\le U(N)\le N!\,2^{\,\sum_{j=1}^{N-1}\varphi(j)}.
\]
In particular, $\log_2 U(N)\le (3/\pi^2)N^2+O(N\log N)$. The exact quadratic enumeration rates, including the connected bipartite rate $2/\pi^2$, were established in Corollary~\ref{cor:upg-enumeration-exact}.
\end{theorem}
\begin{proof}
Every uniformly prime graph on $[N]$ embeds as a spanning subgraph of a labeled copy of $\mathcal Q_N$ by Theorem~\ref{uni:thm:canonicaltemplate}. There are at most $N!$ such copies; each has $\sum_{j=1}^{N-1}\varphi(j)$ edges. Counting all spanning subgraphs proves the finite upper bound. Summing the classical identity $\varphi(j)=j\sum_{d\mid j}\mu_{\rm Mob}(d)/d$ gives $\sum_{j\le x}\varphi(j)=3x^2/\pi^2+O(x\log x)$, since $\sum_{d\ge1}\mu_{\rm Mob}(d)/d^2=6/\pi^2$.
\end{proof}

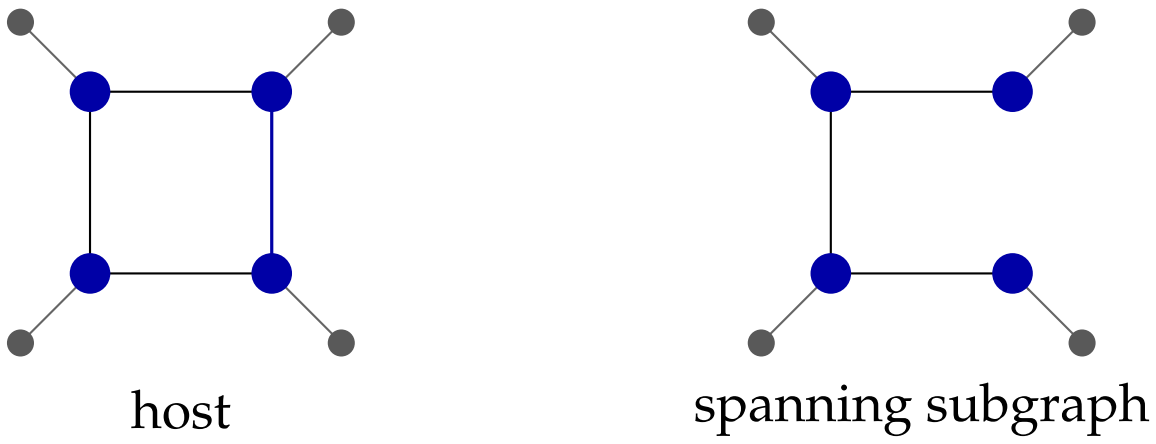
\begin{figure}[!htbp]
\centering
\begin{tikzpicture}[x=1cm,y=1cm,font=\small,dot/.style={circle,fill=black,inner sep=2pt},core/.style={circle,fill=blue!65!black,inner sep=2.7pt},leaf/.style={circle,fill=black!65,inner sep=1.8pt},term/.style={circle,fill=teal!70!black,inner sep=2.8pt},num/.style={circle,draw,fill=white,inner sep=1.5pt,minimum size=5.5mm},numblue/.style={num,draw=blue!70!black,fill=blue!9},numred/.style={num,draw=red!65!black,fill=red!8},boxnode/.style={rectangle,rounded corners=2pt,draw,fill=white,inner sep=3pt},blue/.style={blue!65!black,semithick},light/.style={black!60},red/.style={red!65!black,semithick}]
\coordinate (p0c0) at (0.601,0.601);
\coordinate (p0c1) at (-0.601,0.601);
\coordinate (p0c2) at (-0.601,-0.601);
\coordinate (p0c3) at (0.601,-0.601);
\coordinate (p0l00) at (1.061,1.061);
\coordinate (p0l10) at (-1.061,1.061);
\coordinate (p0l20) at (-1.061,-1.061);
\coordinate (p0l30) at (1.061,-1.061);
\coordinate (p1c0) at (5.501,0.601);
\coordinate (p1c1) at (4.299,0.601);
\coordinate (p1c2) at (4.299,-0.601);
\coordinate (p1c3) at (5.501,-0.601);
\coordinate (p1l00) at (5.961,1.061);
\coordinate (p1l10) at (3.839,1.061);
\coordinate (p1l20) at (3.839,-1.061);
\coordinate (p1l30) at (5.961,-1.061);
\draw (p0c0)--(p0c1);
\draw (p0c1)--(p0c2);
\draw (p0c2)--(p0c3);
\draw[blue] (p0c3)--(p0c0);
\draw[light] (p0c0)--(p0l00);
\draw[light] (p0c1)--(p0l10);
\draw[light] (p0c2)--(p0l20);
\draw[light] (p0c3)--(p0l30);
\draw (p1c0)--(p1c1);
\draw (p1c1)--(p1c2);
\draw (p1c2)--(p1c3);
\draw[light] (p1c0)--(p1l00);
\draw[light] (p1c1)--(p1l10);
\draw[light] (p1c2)--(p1l20);
\draw[light] (p1c3)--(p1l30);
\node[core] at (p0c0) {};
\node[core] at (p0c1) {};
\node[core] at (p0c2) {};
\node[core] at (p0c3) {};
\node[leaf] at (p0l00) {};
\node[leaf] at (p0l10) {};
\node[leaf] at (p0l20) {};
\node[leaf] at (p0l30) {};
\node[core] at (p1c0) {};
\node[core] at (p1c1) {};
\node[core] at (p1c2) {};
\node[core] at (p1c3) {};
\node[leaf] at (p1l00) {};
\node[leaf] at (p1l10) {};
\node[leaf] at (p1l20) {};
\node[leaf] at (p1l30) {};
\node at (0.000,-1.500) {host};
\node at (4.900,-1.500) {spanning subgraph};
\end{tikzpicture}
\caption[Connected spanning-subgraph enumeration]{A bipartite uniformly prime host $C_4\circ K_1$ (left), with a fixed spanning tree in black and one optional edge in blue. Dropping the optional edge gives another connected uniformly prime spanning subgraph (right).}
\label{fig:spanning-subgraph-enumeration}
\end{figure}

\begin{proposition}[Small-order graph enumeration]\label{prop:small-enumeration}
The following counts hold for orders $1\le N\le7$. The last two columns count labeled graphs; a maximal type means an inclusion-maximal uniformly prime graph up to isomorphism, under edge addition on the same vertex set.
\begin{center}
\begin{tabular}{rrrrr}\toprule
$N$ & UPG types & Maximal types & Labeled UPGs & Conn. bipartite UPGs\\\midrule
1&1&1&1&1\\2&2&1&2&1\\3&3&1&7&3\\4&8&1&54&16\\5&18&1&616&185\\6&77&2&17109&2676\\7&275&1&518463&55447\\\bottomrule
\end{tabular}
\end{center}
At order six the two maximal types have respective edge sets
\[
\{01,02,03,04,05,12,13,14,23\},\quad
\{01,02,04,05,12,14,15,23\}.
\]
\end{proposition}
\begin{proof}
Use a fixed lexicographic edge-mask order on the $\binom N2$ possible edges. Construct each interval host over the whole period, take all its vertex relabelings, and mark every submask of each relabeled host. Intersect these downward closures over all host types. Exactly the surviving masks are uniformly prime. Permutation orbits count isomorphism types, and single-edge extensions test maximality since the collection is downward closed. The C++ program \texttt{verify\_small\_host\_types.cpp} performs these exact steps and supplies the maximal masks. The program \texttt{verify\_random\_counts.cpp} also checks connectivity, bipartiteness and the complete edge-count distribution of the surviving masks, giving the labeled counts. Both programs use literal gcds.

The order-six results can be compared with the prescribed-interval classification of~\cite{cat:AbughneimAbughazaleh2024}. The sufficient condition of its Corollary 2.20(ii) is valid, but the common graph named maximal there has a strict uniformly prime supergraph: on vertices $0,\ldots,5$ take its labeled edge set $\{01,02,03,12,13,23,34,35\}$ and add $04$. Every start modulo 30 admits this supergraph (the complete bijection search is in \texttt{verify\_prior\_claims.py}). Thus the maximality phrase in that proof is not necessary for the sufficient condition and does not give an exhaustive maximal-common classification.
\end{proof}

\begin{corollary}[Exact fixed-probability exponential rates]\label{cor:random-up}
Let $P_{\rm UP}(N,p)$ and $P_{\rm UP}^{\rm bip,conn}(N,p)$ denote the respective probabilities that $G(N,p)$ is uniformly prime, and that it is connected, bipartite and uniformly prime. For every fixed $0<p<1$,
\[
\begin{aligned}
 \lim_{N\to\infty}\frac{\log P_{\rm UP}(N,p)}{N^2}
   &=\left(\frac12-\frac3{\pi^2}\right)\log(1-p),\\
 \lim_{N\to\infty}\frac{\log P_{\rm UP}^{\rm bip,conn}(N,p)}{N^2}
   &=\left(\frac12-\frac2{\pi^2}\right)\log(1-p).
\end{aligned}
\]
For $N\ge3$ the finite upper bound
\[
 P_{\rm UP}(N,p)\le N!\,(1-p)^{\binom N2-\sum_{j=1}^{N-1}\varphi(j)}
\]
holds. Moreover $P_{\rm UP}(N,p_N)\to0$ whenever $Np_N\to\infty$.
\end{corollary}
\begin{proof}
By Corollary~\ref{cor:actual-upg-density}, choose a fixed labeled connected uniformly prime host $H_N$ with $e(H_N)=(3/\pi^2+o(1))N^2$, or a connected bipartite uniformly prime host with $e(H_N)=(2/\pi^2+o(1))N^2$. Require all edges of one fixed spanning tree of $H_N$ to occur and every nonedge of $H_N$ to be absent. The other host edges are unrestricted, and the resulting spanning subgraph is connected and uniformly prime, with bipartiteness retained in the second case. The event has probability $p^{N-1}(1-p)^{\binom N2-e(H_N)}$. Taking logarithms and dividing by $N^2$ gives the two lower limits.

For the unrestricted upper bound, use the at most $N!$ labeled copies of $\mathcal Q_N$ from Theorem~\ref{thm:up-count} and require all their nonedges to be absent. For the bipartite upper bound every uniformly prime graph embeds into a labeled copy of $H_{[1,N]}$, and each bipartition gives a cut of that host. There are at most $N!2^N$ choices of the copy and the ordered bipartition, and the cut has at most $M_2(H_{[1,N]})=(2/\pi^2+o(1))N^2$ edges by Theorem~\ref{thm:interval-triangle-free-extremum}. The probability for each choice is at most $(1-p)^{\binom N2-M_2(H_{[1,N]})}$. The factors $N!$ and $2^N$ have logarithms $o(N^2)$, proving the two matching upper limits.

Finally, Theorem~\ref{uni:thm:alpha} requires an independent set of size $\lceil N/2\rceil$; its probability is at most $\binom N{\lceil N/2\rceil}(1-p_N)^{\binom{\lceil N/2\rceil}{2}}\le2^N\exp(-p_N\binom{\lceil N/2\rceil}{2})$, which tends to zero if $Np_N\to\infty$.
\end{proof}

\subsection{Conditional dense random graphs and arithmetic limit kernels}

The fixed-probability exponent can be strengthened to a statement about the structure of the conditioned graph, rather than only the probability of the conditioning event. Conditional dense-graph structure is studied generally via the graphon large deviation principle of Chatterjee and Varadhan~\cite{ChatterjeeVaradhan2011}; here the arithmetic host restriction and the matching extremal transfer give a direct cut-norm argument without a variational large deviation theorem. Write $A_J$ for the adjacency matrix of a graph $J$ on $N$ vertices, and for any matrix $D$ on those vertices put
\[
 \|D\|_{\square,N}=N^{-2}\max_{S,T\subseteq V}\left|\sum_{u\in S,v\in T}D_{uv}\right|.
\]
The sets $S,T$ need not be disjoint. A consecutive prime labeling transports a graph on $[N]$ to a spanning subgraph of the interval host $H_I$.

\begin{theorem}[Conditional extremal structure at fixed edge probability]\label{thm:conditional-dense-structure}
Fix $0<p<1$. Let $\mathcal C$ be the class of all graphs, the $K_{r+1}$-free graphs for a fixed $r\ge2$, or the $r$-colorable graphs for a fixed $r\ge2$, and put respectively
\[
 a=3/\pi^2,\qquad a=f_r,\qquad a=l_r .
\]
Let $\mathcal E_N$ be the event that $G=G(N,p)$ is uniformly prime and belongs to $\mathcal C$, optionally with the further requirement of connectivity. Then
\[
 \log\Pr(\mathcal E_N)
 =\left(\tfrac12-a\right)N^2\log(1-p)+o(N^2).
\]
For every $\varepsilon>0$ there are $c>0$ and $N_0$ such that, conditional on $\mathcal E_N$, with probability at least $1-e^{-cN^2}$ for $N\ge N_0$, the following holds simultaneously for every consecutive prime labeling of $G$ on every interval $I$ of length $N$. In the transported labeling there is a spanning subgraph $J\subseteq H_I$ belonging to $\mathcal C$ such that
\[
 e(J)\ge(a-\varepsilon)N^2,\qquad
 \|A_G-pA_J\|_{\square,N}\le\varepsilon.
\]
Here $J$ need not itself be uniformly prime or connected. In the unrestricted class one may always take $J=H_I$. In the three-colorable and $K_4$-free classes, one may always take $J=C_I^{(3)}$ for the approximation assertion (the cut is also asymptotically extremal). In the bipartite and triangle-free classes one may take $J=C_I(B)$, where $B\subseteq O_I$ has $e(H_I[B])\le\varepsilon N^2$.
\end{theorem}
\begin{proof}
Theorem~\ref{thm:upg-density-transfer} and Corollary~\ref{cor:actual-upg-density} provide connected uniformly prime graphs $H$ in $\mathcal C$ with $e(H)=(a+o(1))N^2$ at every sufficiently large order. For $M=\binom N2$, requiring a fixed spanning tree of $H$ to occur and all $M-e(H)$ nonedges of $H$ to be absent proves
\[
 \Pr(\mathcal E_N)\ge p^{N-1}(1-p)^{M-e(H)}
 =\exp\bigl((\tfrac12-a)N^2\log(1-p)+o(N^2)\bigr).
\]

We first construct a family of containing graphs on the vertex set of each interval. For the unrestricted case use $H_I$ alone; for the colorable case use the intersections of $H_I$ with all spanning $r$-part cuts, of which there are at most $r^N$. For the clique-free case the graph-container theorem of Saxton and Thomason~\cite[Theorem 2.3]{SaxtonThomason2015} supplies $\exp(o(N^2))$ graphs on the $N$ positions such that every $K_{r+1}$-free graph is contained in one of them and each has $o(N^{r+1})$ copies of $K_{r+1}$. To obtain the simultaneous little-oh assertions from that theorem, apply it with error $1/j$ for each fixed positive integer $j$, and increase $j$ sufficiently slowly with $N$ so that the logarithm of the number of containers divided by $N^2$ also tends to zero. Intersect every container with $H_I$. By the graph removal lemma (see Fox~\cite{Fox2011Removal}), each such intersection $D$ can be made $K_{r+1}$-free by removing $o(N^2)$ edges, uniformly over the family. The uniformity follows since the copy bound is uniform and the removal lemma depends only on the fixed forbidden graph and the error parameter.

In all three cases there are $\exp(o(N^2))$ possibilities for $D$, and to each we assign a spanning subgraph $J_D\subseteq D$ belonging to $\mathcal C$ with $e(D)-e(J_D)=o(N^2)$ uniformly (take $J_D=D$ in the first two cases). By the uniform interval extremal theorem, or the unrestricted host count,
\[
 e(D)\le(a+o(1))N^2.
\]
The interval hosts are periodic in the start, with period dividing $\prod_{\ell<N,\ \ell\text{ prime}}\ell$; there are at most $N^N$ residues. Together with the $N!$ bijections to the positions, this gives a total of $\exp(o(N^2))$ indexed containing graphs, counting all starts and all permutations. In particular, each admissible labeling of a graph in $\mathcal E_N$ puts its edges inside at least one of its corresponding containing graphs. For a fixed such graph $D$ the event $G\subseteq D$ has probability $(1-p)^{M-e(D)}$. Summing these probabilities gives the matching upper bound for $\Pr(\mathcal E_N)$.

If $e(J_D)<(a-\varepsilon)N^2$, then $e(D)\le(a-\varepsilon/2)N^2$ for large $N$. The union bound over these $D$, divided by the established lower bound for $\Pr(\mathcal E_N)$, is exponentially small in $N^2$ for fixed $\varepsilon$. For any other $D$, conditional on $G\subseteq D$ the edges of $D$ are retained independently with probability $p$. For each $S,T$, the sum in the cut norm of $A_G-pA_D$ is a sum of independent centered variables with coefficients $0,1,2$. The bounded-variable exponential inequality gives probability at most $2\exp(-c_0\varepsilon^2N^2)$ for absolute value exceeding $\varepsilon N^2/2$, with an absolute $c_0>0$. There are at most $4^N$ choices of $S,T$. Also $\|A_D-A_{J_D}\|_{\square,N}\le 2(e(D)-e(J_D))/N^2=o(1)$ uniformly. Hence the probability of $G\subseteq D$ and failure of the asserted cut approximation for $J_D$ is at most
\[
 (1-p)^{M-e(D)}\exp(-c_1\varepsilon^2N^2)
\]
for large $N$ and an absolute $c_1>0$. Multiply by the subexponential number of choices and divide again by the lower bound for $\Pr(\mathcal E_N)$. The edge upper bound for $D$ leaves a strictly negative exponential rate. In particular the exceptional event includes failure at even one labeling, as required. These arguments apply without change when connectivity is required.

In the unrestricted case the assignment is $J_D=H_I$. For the $K_4$-free and three-colorable cases, the preceding result with a sufficiently small fixed tolerance, followed by Theorem~\ref{thm:interval-k4-stability}, gives the approximation by $C_I^{(3)}$, since that stability bound controls the number of changed edges. For the triangle-free and bipartite cases apply Theorem~\ref{thm:interval-triangle-stability}. For a prescribed final tolerance, first choose $y$ large enough that the terms $1/(y\log y)$ multiplied by $(\log y)^3$ are as small as needed, then choose the tolerance in the general result small enough, and finally take $N$ large enough for $P/N$ to be negligible. This gives both the cut approximation and the assertion on $e(H_I[B])$; the cut's size is asymptotically optimal to the required tolerance by the size identity in that theorem. In each case the probability of the exceptional event remains exponentially small at the new fixed tolerance.
\end{proof}

There is also a fixed-edge-count form. Let $h(u)=-u\log u-(1-u)\log(1-u)$ on $0<u<1$.

\begin{corollary}[Enumeration and structure at prescribed edge density]\label{cor:conditional-fixed-size}
Under the same choices of $\mathcal C$ and $a$, let $m=m_N$ be integers with $m/N^2\to b\in(0,a)$. The number of labeled uniformly prime graphs belonging to $\mathcal C$ with exactly $m$ edges, either with connectivity imposed or without it, is
\[
 \exp\bigl((a h(b/a)+o(1))N^2\bigr).
\]
For a uniformly chosen graph from either family, all the structural conclusions of Theorem~\ref{thm:conditional-dense-structure} hold with $p=b/a$ and exponentially small exceptional probability for every fixed tolerance.
\end{corollary}
\begin{proof}
Set $p=b/a$. All $m$-edge graphs have the same $G(N,p)$ probability $p^m(1-p)^{M-m}$. The upper bound for $\Pr(\mathcal E_N,e(G)=m)$ is the upper bound for $\Pr(\mathcal E_N)$ from the theorem. In the lower construction with the host $H$, after retaining a fixed spanning tree the number of other edges is binomial with parameters $e(H)-N+1$ and $p$. The required value $m-N+1$ is asymptotically $p(e(H)-N+1)+o(N^2)$, and lies strictly between zero and the number of trials for large $N$. Stirling's formula shows its probability is $\exp(-o(N^2))$. The lower bound for the joint event therefore has the same quadratic rate as $\Pr(\mathcal E_N)$. Dividing by the common probability of an $m$-edge graph gives the stated enumeration exponent. In addition $\Pr(e(G)=m\mid\mathcal E_N)=\exp(-o(N^2))$, so the exponential structural estimate survives this further conditioning.
\end{proof}

For the unrestricted and four-clique-free classes these approximating hosts have explicit limit kernels. Let $\Omega=\{0,1\}^{\mathcal P}$ with independent prime coordinates having probability $1/\ell$ of being one at prime $\ell$. Define the symmetric measurable kernel
\[
 W(x,y)=\mathbf1_{\{x_\ell y_\ell=0\text{ for every prime }\ell\}} .
\]
Give $x\in\Omega$ color $1$ if $x_2=1$, color $2$ if $x_2=x_3=x_5=x_7=0$, and color $3$ otherwise. Denote this color by $c(x)$, and put $W_3(x,y)=W(x,y)\mathbf1_{c(x)\ne c(y)}$. These are graphons, that is, symmetric measurable kernels in $[0,1]$ on a probability space. For a fixed simple graph $F$, its homomorphism density in a kernel $U$ is
\[
 t(F,U)=\int_{\Omega^{V(F)}}\prod_{uv\in E(F)}U(x_u,x_v)\,d\mu^{\otimes V(F)}.
\]
For a finite graph $G$, define $t(F,G)$ by the same formula with the uniform measure on $V(G)$ and its adjacency matrix as kernel.

\begin{corollary}[Explicit conditional arithmetic graphons]\label{cor:conditional-arithmetic-kernels}
In the unrestricted conditional ensemble of Theorem~\ref{thm:conditional-dense-structure}, and in that of Corollary~\ref{cor:conditional-fixed-size} with $p=b/a$, for every finite simple graph $F$,
\[
 t(F,G)\ \longrightarrow\ t(F,pW)
 =p^{|E(F)|}\prod_{\ell\text{ prime}}
 \left(\sum_{S\in\mathcal I(F)}\ell^{-|S|}
     (1-1/\ell)^{|V(F)|-|S|}\right)
\]
in probability, with exceptional probability exponentially small in $N^2$ for every fixed positive tolerance. Here $\mathcal I(F)$ consists of the independent vertex subsets of $F$. The same statement in the $K_4$-free and three-colorable classes holds with $t(F,pW_3)$, using the prescribed colors at primes $2,3,5,7$ in the finite factor and the same independent-set factors at all larger primes. Induced subgraph densities converge to their corresponding kernel integrals as well. These results include the uniform distribution on labeled graphs in the respective uniformly prime classes by taking $p=1/2$.

In particular, in the unrestricted case the empirical distribution of degrees divided by $N$ converges weakly in probability to the law of
\[
 p\prod_{\ell\text{ prime}:X_\ell=1}(1-1/\ell),
 \qquad X_\ell\text{ independent},\quad \Pr(X_\ell=1)=1/\ell.
\]
The same conclusions hold in the connected versions of the ensembles.
\end{corollary}
\begin{proof}
For a kernel with values in $[0,1]$, telescoping the edge factors in the density of $F$ bounds the difference between its densities in two kernels on the same space by $|E(F)|$ times their cut-norm difference. In fact, after fixing all vertices other than the two endpoints of the changed edge, the other factors depending on those endpoints separate into functions with values in $[0,1]$ of the two individual coordinates; integration of their level sets proves the cut-norm bound. Thus the conditional approximation theorem reduces the question to the corresponding interval hosts and their prescribed cuts.

For fixed $y\ge7$, keep only the divisibility conditions at primes at most $y$. The relative frequencies of all the finitely many types in an interval tend uniformly in its start to the independent prime-coordinate masses, by counting complete periods of $\prod_{\ell\le y}\ell$. The associated type kernel has homomorphism densities tending to those of the corresponding finite-coordinate truncation of $W$ or $W_3$; in a finite host the exclusion of diagonal matrix entries has effect $O_F(1/N)$. In the interval, the unordered pairs lost when imposing the remaining primes are at most
\[
 \sum_{y<\ell<N}\binom{\lfloor N/\ell\rfloor+1}{2}
 \ll N^2\sum_{j>y}j^{-2},
\]
since no prime at least $N$ divides both distinct labels. On the product space the integral of the pairs deleted by those remaining primes is at most $\sum_{j>y}j^{-2}$ as well. Hence truncation affects each fixed density by $O_F(1/y)$ uniformly; let $y$ increase after taking the large-order limit. The deterministic convergence of the host densities together with the conditional norm bound proves the asserted exponential concentration. Equivalently the conditioned graphons converge in cut distance to these kernels: for each fixed $y$, match the common masses of the finitely many type classes and discard the vanishing unmatched mass, and then use the same truncation bounds.

The unthinned product is the classical density for tuples with prescribed pairwise coprimality conditions, obtained by Hu~\cite{Hu2014Pairwise} and with sharper initial-interval error by Arias de Reyna and Heyman~\cite{AriasHeyman2015}; see also T\'oth~\cite[Theorem~1]{Toth2024CoprimeTuples}. For $W$, a set of occupied prime coordinates among the independent samples $(x_v)_{v\in V(F)}$ is allowable exactly when the occupied vertices form an independent set of $F$. Independence across primes gives the product formula, which converges by the union bound $|E(F)|/\ell^2$ on each factor's failure probability. For $W_3$, the first four prime coordinates must additionally assign different colors to each adjacent pair; summing the product probabilities of those finite admissible assignments gives the first factor. At larger primes only the independent-set factors remain. Inclusion--exclusion on the absent edges proves the induced-density statement. Finally the star homomorphism densities are the moments of the empirical normalized degree measure. Under $pW$ the degree of $x$ is $p\prod_{\ell:x_\ell=1}(1-1/\ell)$ by independent coordinates; the infinite product is positive almost surely because $\sum_\ell\mathbb E(X_\ell/\ell)<\infty$. Its moments are the limiting star densities. Polynomial approximation of continuous functions on $[0,1]$ proves weak convergence in probability.
\end{proof}

The limit kernels concern dense conditioned graphs and do not decide the sparse uniform-primality threshold. For larger fixed clique restrictions the conditional extremal theorem holds without a uniqueness assumption or a known exact value of the coefficient $f_r$; identifying the limit kernels in those cases requires additional extremal information. For triangle-free graphs the nonuniqueness of the extremal interval cuts prevents the same argument from selecting a single limit kernel.

\subsection{All dense limits and sharp motif stability}\label{sec:upg-limit-class}

The arithmetic graphon $W$ on the independent prime-coordinate space $(\Omega,\mu)$ was defined above Corollary~\ref{cor:conditional-arithmetic-kernels}. We now characterize the entire dense limit class, not merely the limiting kernels of edge-extremal graphs. We use the usual graphon convention of identifying kernels with equal homomorphism densities for every finite simple graph. Say that $U$ is \emph{dominated by $W$ after coupling} if it has a weakly isomorphic representative $\widetilde U$ on a probability space $(Z,\nu)$ admitting a measure-preserving map $\phi:Z\to\Omega$ such that
\[
 0\le \widetilde U(z,z')\le W(\phi(z),\phi(z'))\quad\text{for }\nu^{\otimes2}\text{-almost all }(z,z').
\]
The additional coordinates in $Z$ are allowed: domination is not required on the prime-coordinate space alone. This definition is invariant under weak isomorphism.

\begin{theorem}[Exact dense limit class]\label{thm:upg-limit-class}
For a graphon $U$ the following statements are equivalent.
\begin{enumerate}
\item There is a sequence of uniformly prime graphs of orders tending to infinity whose homomorphism densities converge to those of $U$.
\item $U$ is dominated by the arithmetic graphon $W$ after coupling.
\item There exist connected uniformly prime graphs $G_N$ of every sufficiently large order $N$ such that $t(F,G_N)\to t(F,U)$ for every finite simple graph $F$.
\end{enumerate}
\end{theorem}
\begin{proof}
Write $C_N$ for the ordinary coprimality graph of the initial interval $[1,N]$. Its dense limit is $W$: for a fixed prime cutoff $y$, the vertex frequencies of the divisibility types at primes at most $y$ converge to their independent-coordinate masses by complete-period counting. The normalized number of edges removed by the remaining primes is at most $\sum_{p>y}p^{-2}$, and the same tail bounds the difference of the truncated and full arithmetic graphons. Taking $N\to\infty$ and then $y\to\infty$ proves convergence of all homomorphism densities, just as in the proof of Corollary~\ref{cor:conditional-arithmetic-kernels}.

For necessity label a sequence as in (1) by an ordinary prime labeling, so $G_N\subseteq C_N$ after relabeling (here $N$ ranges over the given sequence of orders). Color every pair with one of three colors, according as it is absent from $C_N$, present only in $C_N$, or present in $G_N$. Pass to a subsequence on which every finite colored sampling density converges, by diagonal compactness of the countably many numbers in $[0,1]$. By the compact decorated graph limit theorem of Lov\'asz and Szegedy~\cite[Theorem~2.5]{LovaszSzegedy2010Decorated}, applied to a discrete three-element decoration space, the limit has three nonnegative symmetric kernels $P_0,P_1,P_2$ on the unit interval with $P_0+P_1+P_2=1$ almost everywhere. Summing the colors shows that $P_2$ is weakly isomorphic to $U$ and $P_1+P_2$ is weakly isomorphic to $W$. The graphon equivalence theorem (see Janson~\cite[Theorem~8.6]{Janson2013Graphons}) gives a common probability space and measure-preserving maps on which the pullbacks of $P_1+P_2$ and $W$ agree almost everywhere. Pulling back $P_2$ as well gives a representative of $U$ bounded by $W$ in that coupling. This proves (2).

For sufficiency fix a coupling as in (2) and write $U$ for its representative on $Z$. By Corollary~\ref{cor:actual-upg-density}, for each sufficiently large $N$ there is a connected uniformly prime host $H_N$ of order $N$ with $|E(H_N)|=(3/\pi^2+o(1))N^2$. Label it as a spanning subgraph of $C_N$. Since $|E(C_N)|=(3/\pi^2+o(1))N^2$, the number of edges of $C_N$ absent from $H_N$ is $o(N^2)$.

Fix a finite prime cutoff $y$. For vertex $i\in[1,N]$ independently sample $z_i\in Z$ according to the conditional measure given the first prime coordinates of $\phi(z_i)$ up to $y$, set equal to the divisibility pattern of $i$. Every pattern has positive mass, so all these conditional laws exist. Form a random simple graph $J_N$ by inserting each edge $ij$ conditionally independently with probability $U(z_i,z_j)$. If $i,j$ share a prime at most $y$, their sampled coordinates show that the corresponding probability is zero almost surely. Hence at most $O(N^2\sum_{p>y}p^{-2})+o(N^2)$ edges can be lost by intersecting $J_N$ with $H_N$, deterministically apart from null events.

For fixed $y$ the average of the $N$ sampling laws tends in total variation to $\nu$, since the proportions of the finitely many types tend to their exact masses. For a fixed simple $F$, the expectation of $t(F,J_N)$ therefore tends to $t(F,U)$: terms with repeated vertex indices contribute $O_F(1/N)$, while averaging over all independent choices of distinct indices is equivalent up to that error to using the product of the average sampling law. Its variance is $O_F(1/N)$, because the random variables associated to index assignments with disjoint vertex images are independent and the remaining pairs of assignments number $O_F(N^{2|V(F)|-1})$. Thus for any fixed finite list of test graphs the density errors tend to zero in probability. Intersect with $H_N$ and add the edges of a fixed spanning tree of $H_N$. The result is connected and uniformly prime, since it is a spanning subgraph of $H_N$. A change of $o(N^2)+O(N^2\sum_{p>y}p^{-2})$ edges, including the spanning tree, affects the density of $F$ by at most $o_F(1)+O_F(\sum_{p>y}p^{-2})$ by telescoping edge factors. Choosing successive larger cutoffs and thresholds in $N$ for successively more test graphs and smaller tolerances gives a deterministic choice at every sufficiently large order with the stated convergence. This is (3), and (3) implies (1).
\end{proof}

\begin{corollary}[Simultaneous motif extrema and forbidden families]\label{cor:upg-limit-motifs}
For each finite simple graph $F$, the maximum number of copies of $F$ (not necessarily induced) in a uniformly prime graph of order $N$ is
\[
 \frac{N^{|V(F)|}}{|\operatorname{Aut}(F)|}\left(\prod_{p\ {\rm prime}}\sum_{I\in\mathcal I(F)}p^{-|I|}(1-1/p)^{|V(F)|-|I|}+o(1)\right),
\]
with the same formula under connectivity. A single sequence of connected uniformly prime graphs realizes all these asymptotic maxima simultaneously.

More generally, for a finite family $\mathcal B$ of forbidden graphs each having at least one edge, the dense limits of $\mathcal B$-free uniformly prime graphs are precisely the graphons dominated by $W$ after coupling and satisfying $t(B,U)=0$ for all $B\in\mathcal B$. The same statement holds with connectivity imposed if every edge of every member of $\mathcal B$ lies on a cycle.
\end{corollary}
\begin{proof}
Domination makes $t(F,U)\le t(F,W)$, and $W$ itself is attainable by connected graphs at all sufficiently large orders. Alternatively the ordinary interval hosts bound all counts directly. The Euler product is the unthinned independent-coordinate calculation in the proof of Corollary~\ref{cor:conditional-arithmetic-kernels}; the number of noninjective homomorphisms is $O_F(N^{|V(F)|-1})$, giving the claimed conversion to copies. For the forbidden-family statement, necessity follows by taking limits. For sufficiency use Theorem~\ref{thm:upg-limit-class}, then the graph removal lemma (cf.~\cite{Fox2011Removal}) separately for each member of the finite family, deleting $o(N^2)$ edges in total. Edge deletion preserves uniform primality. If all forbidden edges lie on cycles, join the resulting components by edges of the original connected host used before the deletions: after contracting the components, take a spanning tree in that connected quotient. The added edges are bridges, so none can occur in a copy of a forbidden graph. This preserves uniform primality by taking a spanning subgraph of the original host and does not change the limit.
\end{proof}

\begin{theorem}[Sharp triangle-density onset in the dense limit class]\label{thm:upg-triangle-density-onset}
Let $J=6/\pi^2$, and let $\mathcal U$ be the graphons dominated by $W$ after coupling, equivalently the dense uniformly prime limits of Theorem~\ref{thm:upg-limit-class}. As $\epsilon\downarrow0$,
\[
 \boxed{\displaystyle
 \inf_{\substack{U\in\mathcal U\\t(K_2,U)\ge 2J/3+\epsilon}}
 t(K_3,U)
 = (3e^{-\gamma}+o(1))\frac{\epsilon}{\log\log(1/\epsilon)}.}
\]
The same formula holds with equality in the edge constraint, and for limits of connected uniformly prime graphs.
\end{theorem}
\begin{proof}
Use a representative on $(Z,\nu)$ as in Theorem~\ref{thm:upg-limit-class}, with measure-preserving projection $\phi$ to $\Omega$. Tilt the independent triple law $\nu^3$ by the infinite density $R_\infty$ of Lemma~\ref{lem:triangle-likelihood-tail} evaluated on the three projected patterns. The resulting probability law $Q$ has, on any pair of slots, density $W(\phi(z),\phi(z'))/J$ with respect to $\nu^2$. To verify this, integrate out the third independent slot: at each finite prime cutoff the corresponding pair marginal is the one from Lemma~\ref{lem:primewise-clique-coupling}; the infinite marginal follows by the dominated convergence of the densities proved in Lemma~\ref{lem:triangle-likelihood-tail}, and by convergence of the truncated pair compatibility indicators. Thus the pair expectation of $U$ under $Q$ is $t(K_2,U)/J$, since $U$ vanishes where $W=0$.

For numbers $a,b,c\in[0,1]$, $a+b+c\le2+abc$ (for instance, count the successes of three independent Bernoulli trials of probabilities $a,b,c$). Under $Q$ this inequality for the three $U$-values gives
\[
 \mathbb E_Q(U_{12}U_{13}U_{23})
 \ge 3t(K_2,U)/J-2\ge3\epsilon/J .
\]
By Lemma~\ref{lem:triangle-likelihood-tail} with $h=\epsilon$, outside a set of $Q$-mass $O(\epsilon^2)$ the density is at most $(e^\gamma/J+o(1))\log\log(1/\epsilon)$. The product of the three $U$-values is at most one. Hence
\[
 3\epsilon/J\le
 (e^\gamma/J+o(1))\log\log(1/\epsilon)t(K_3,U)+o(\epsilon),
\]
proving the uniform lower bound even for the inequality constraint.

For sharpness use the parity-cut kernel $U_0(x,x')=W(x,x')\mathbf1_{x_2\ne x'_2}$ on $\Omega$. It has $t(K_2,U_0)=2J/3$. Take $y=\frac12\log(1/\epsilon)$ and the pattern classes $A_y,B_y$ that are the counterparts of $A,B$ in the proof of Theorem~\ref{thm:upg-sharp-triangle-supersaturation}: $A_y$ is odd and occupied at every odd prime at most $y$, while $B_y$ is unoccupied at every prime at most $y$. Their measures are $\alpha_y=\prod_{p\le y}p^{-1}$ and $v_y=\prod_{p\le y}(1-1/p)$. The ordered compatible edge mass between the two classes is $d_y=2\alpha_y v_y\prod_{p>y}(1-p^{-2})=\epsilon^{1/2+o(1)}\gg\epsilon$. Add $\epsilon/d_y$ times this part of the kernel $W$ to $U_0$. The result is dominated by $W$ and has edge excess exactly $\epsilon$, since both classes are odd and disjoint. Every triangle has exactly one even vertex and an added odd--odd edge. Conditional on that ordered edge's compatible patterns, the probability that the independent third vertex is even and compatible with both endpoints is
\[
 v_y\prod_{p>y}\left(1-\frac{2}{p(p+1)}\right).
\]
Indeed it must be even and avoid all odd primes at most $y$; at each remaining prime the compatible-pair law has occupation probability $2/(p+1)$, independent of the third vertex's Bernoulli $1/p$ occupation. There are three choices of the position of the even vertex. Thus the constructed kernel has triangle homomorphism density exactly
\[
 3\epsilon v_y\prod_{p>y}\left(1-\frac{2}{p(p+1)}\right)
 =(3e^{-\gamma}+o(1))\frac{\epsilon}{\log\log(1/\epsilon)}
\]
by Mertens' theorem and the convergence of the tail product. Connectivity in the limiting realization follows from Theorem~\ref{thm:upg-limit-class}.
\end{proof}

The classical triangle-density problem solved by Razborov~\cite{Razborov2008TriangleDensity} imposes only an edge density on an unrestricted graph; in particular the minimum stays zero up to edge homomorphism density $1/2$. The arithmetic onset at $2J/3=4/\pi^2<1/2$ instead has positive supersaturation with a sharp double-logarithmic loss relative to the edge excess. The construction above adds edges across rare divisibility classes rather than altering the part sizes of an unrestricted complete multipartite graph. The supplementary verifier \texttt{anc/extremal/verify\_triangle\_supersaturation.py} independently checks the local likelihood ratios and the exact edge and triangle identities for finite prime truncations using rational arithmetic. The asymptotic proofs do not depend on finite verification.

We next quantify the rigidity of the motif maxima. For a finite simple graph $F$ with at least one edge put
\[
 d(F)=\min_{uv\in E(F)}\bigl(\max\{\deg_F(u),\deg_F(v)\}-1\bigr),\qquad
 L(\delta)=\log\log(e^e/\delta)\quad(0<\delta\le1).
\]

\begin{theorem}[Sharp logarithmic motif stability]\label{thm:upg-motif-stability}
For each such $F$ there is a constant $c_F>0$ with the following property. If $U$ is a dense uniformly prime limit, put $\delta=t(K_2,W)-t(K_2,U)$. When $\delta>0$,
\[
 t(F,W)-t(F,U)\ge c_F\frac{\delta}{L(\delta)^{d(F)}}.
\]
In particular $W$ is the unique maximizing graphon up to weak isomorphism for every $F$ with an edge. For $F=K_r$, $r\ge2$, the logarithmic power $d(F)=r-2$ is sharp: there is a sequence of dominated graphons $U_j$ with $\delta_j\downarrow0$ for which the ratio of their motif deficit to $\delta_j/L(\delta_j)^{r-2}$ stays bounded above and below by positive constants depending only on $r$. All these graphons arise from connected uniformly prime graphs.
\end{theorem}
\begin{proof}
Use the coupled representation from Theorem~\ref{thm:upg-limit-class}, writing $W$ also for its pullback. Put $D=W-U$. Then $0\le D\le1$ and $\int D=\delta$. Choose an edge $uv$ attaining $d=d(F)$ and let $K(x,y)$ be the conditional product expectation of the remaining edge factors of $F$ evaluated in $W$ after the prime-coordinate labels of $u,v$ have been fixed to $x,y\in\Omega$. Replacing just the chosen edge factor by $U$ and leaving all other edge factors equal to $W$ gives
\[
 t(F,W)-t(F,U)\ge\int_{Z^2} D(z,z')K(\phi(z),\phi(z'))\,d\nu(z)d\nu(z').
\]
It suffices to bound this integral on the set where $W(x,y)=1$, since $D$ vanishes elsewhere.

For each prime $p$, under the compatibility condition $W(x,y)=1$ at most one endpoint is occupied. If neither is occupied, the probability that the other vertices obey the remaining edge constraints at $p$ is exactly the independent-set factor $a_p$ for $F-\{u,v\}$. If one endpoint is occupied, force all its other neighbors to be unoccupied, at a cost at most $d$ factors of $1-1/p$. Conditional on those zeros, the chance of satisfying the constraints inside $F-\{u,v\}$ is at least $a_p$, since forcing zeros can only help. Since $a_p>0$ and $1-a_p\le |E(F)|/p^2$, their infinite product $a_F=\prod_pa_p$ is positive. Independence across primes gives
\[
 K(x,y)\ge a_F\Big(\prod_{p:x_p+y_p>0}(1-1/p)\Big)^d.
\]
The random product is positive almost surely, as the expected sum of the reciprocals of occupied primes at independent endpoints is finite.

For a cutoff $y_0\ge2$, write $T=\sum_{p>y_0}(X_p+Y_p)/p$, where $X,Y$ are independent samples from $\Omega$. Its exponential moment satisfies
\[
 \mathbb E e^{y_0 T}=\prod_{p>y_0}\left(1+\frac{e^{y_0/p}-1}{p}\right)^2
 \le \exp\left(2(e-1)y_0\sum_{p>y_0}p^{-2}\right)\le C
\]
for an absolute $C$. The inequality uses $e^s-1\le(e-1)s$ on $0\le s\le1$. Hence $\Pr(T>1)\le Ce^{-y_0}$. Choose $y_0=\max\{2,\lceil\log(2C/\delta)\rceil\}$. The exceptional set has probability at most $\delta/2$ also in the coupling, since the two projected endpoints are independent with law $\mu$. On its complement, Mertens' product estimate and $-\log(1-1/p)\le2/p$ for $p\ge2$ imply
\[
 \prod_{p:x_p+y_p>0}(1-1/p)\ge e^{-2}\prod_{p\le y_0}(1-1/p)\gg (\log(2y_0))^{-1}\gg L(\delta)^{-1}.
\]
Since $D\le1$, at least $\delta/2$ of its integral lies on the good set. Substitution gives the stated lower bound. If the motif deficit vanishes then $\delta=0$; since $W-U\ge0$, the two graphons coincide almost everywhere under their coupling. This proves uniqueness.

For sharpness fix $r\ge2$ and let $A_y=\{x:x_p=1\text{ for all }p\le y\}$, $y\ge2$. Define the graphon $U_y$ by deleting from $W$ all edges incident to $A_y$. Its edge deficit is
\[
 \delta_y=2\mu(A_y)\prod_{p\le y}(1-1/p)\prod_{p>y}(1-p^{-2}),
 \qquad \mu(A_y)=\prod_{p\le y}p^{-1}.
\]
Indeed $A_y$ is independent in $W$, and two endpoints of one retained edge cannot both belong to it. Similarly at most one vertex of a $K_r$ clique can lie in $A_y$. Its exact homomorphism-density deficit is
\[
 r\mu(A_y)\left(\prod_{p\le y}(1-1/p)\right)^{r-1}
 \prod_{p>y}\left((1-1/p)^r+\frac rp(1-1/p)^{r-1}\right).
\]
Both tail products tend to one for fixed $r$. By the prime number theorem and Mertens' estimate, $-\log\mu(A_y)\sim y$, $L(\delta_y)\sim\log y$, and the first product over $p\le y$ is asymptotic to $e^{-\gamma}/\log y$. Thus the ratio is bounded above and below as asserted. Taking $y$ through the primes gives deficits decreasing to zero. Each $U_y$ is dominated by $W$ and is attainable by connected graphs by Theorem~\ref{thm:upg-limit-class}.
\end{proof}

\begin{corollary}[Finite asymptotic motif stability]\label{cor:upg-finite-motif-stability}
Fix $F$ with an edge. Uniformly over all uniformly prime graphs $G$ of order $N$, writing $\delta_G=\max\{0,t(K_2,W)-t(K_2,G)\}$, we have
\[
 t(F,W)-t(F,G)\ge c_F\frac{\delta_G}{L(\delta_G)^{d(F)}}-o(1)
\]
as $N\to\infty$, with the right-hand fraction interpreted as zero at $\delta_G=0$. In particular, if a sequence asymptotically maximizes the count of any fixed $F$ with an edge, it is asymptotically edge-extremal and converges in dense graph limit to $W$.
\end{corollary}
\begin{proof}
If the uniform asymptotic inequality fails for a fixed positive tolerance along a sequence, graphon compactness gives a subsequential dense limit (also a special case of the decorated compactness theorem used above). It is dominated by $W$ by Theorem~\ref{thm:upg-limit-class}. The relevant homomorphism densities and the continuous function $\delta/L(\delta)^{d(F)}$, extended at zero, pass to the limit, contradicting Theorem~\ref{thm:upg-motif-stability}. The same compactness argument and uniqueness show the convergence assertion. No effective rate for the last $o(1)$ is asserted here.
\end{proof}

\subsection{Spectral extremality and sharp stability}\label{sec:upg-spectral}

The spectrum of the ordinary coprimality matrix, including its limiting Perron eigenvalue and eigenvectors, was determined by Don Zagier in Appendix C of~\cite{CoprimeQuantumChain2017}. We recall the relevant spectral data in graphon form, and use them to obtain extremality and a sharp stability theorem for the entire uniformly prime limit class. For a nonnegative symmetric kernel $V$ write $T_V$ for its integral operator on $L^2$ and $\lambda(V)=\|T_V\|_{2\to2}$ for its spectral radius, which equals its largest eigenvalue by the variational principle and nonnegativity of the kernel.

\begin{lemma}[Perron data of the arithmetic kernel]\label{lem:arithmetic-perron}
For each prime $p$ put
\[
 a_p=\frac{p-1+\sqrt{(p-1)(p+3)}}{2p},\qquad
 r_p=\frac{1-1/p}{a_p},\qquad
 R=\prod_p a_p.
\]
Then $\lambda(W)=R>0$. Its positive unit Perron function is
\[
 v(x)=C_0\prod_{p:x_p=1}r_p,\qquad
 C_0=\prod_p(1-1/p+r_p^2/p)^{-1/2}.
\]
Moreover, on the orthogonal complement of $v$ the operator norm is at most $R/2$. These assertions about the nonzero spectral data remain valid after any measure-preserving pullback of $W$ (with $v$ pulled back as well).
\end{lemma}
\begin{proof}
For the factor at $p$, use the orthonormal basis of normalized indicators of the coordinate values $0,1$. Its two-by-two matrix is
\[
 \begin{pmatrix}1-1/p&\sqrt{(1-1/p)/p}\\
 \sqrt{(1-1/p)/p}&0\end{pmatrix}.
\]
The eigenvalues are $a_p$ and $-b_p$, with $b_p=(1-1/p)/(pa_p)$. A positive unit eigenfunction has values $c_p,c_pr_p$, where $c_p=(1-1/p+r_p^2/p)^{-1/2}$. We have $1-1/p\le a_p\le1$ (the lower bound follows from the diagonal entry and the upper from the Hilbert--Schmidt norm), and $1-a_p=O(p^{-2})$ by the explicit formula. Hence $1-1/p\le r_p\le1$, $c_p=1+O(p^{-2})$, and both displayed constant products converge to positive finite numbers. Also $b_p/a_p\le 1/(p-1)\le1/2$ for $p\ge3$, and $b_2/a_2=(3-\sqrt5)/2<1/2$.

The truncation $W_y$ keeping the primes at most $y$ has a tensor-product operator on the finite-coordinate functions and vanishes on their orthogonal complement. Its top eigenvalue is $R_y=\prod_{p\le y}a_p$, with normalized eigenfunction $v_y=\prod_{p\le y}c_pr_p^{x_p}$. All other spectral values have modulus at most $R_y/2$. The bound $\|W-W_y\|_2^2\le\sum_{p>y}p^{-2}$ gives operator-norm convergence, and $R_y\to R$. Since $\sum_p x_p/p<\infty$ almost surely by its finite expectation, $v_y\to v>0$ almost surely; the uniform bound by $C_0$ gives $L^2$ convergence. In particular $\|v\|_2=1$ and $T_Wv=Rv$. For any unit function $f\perp v$, its projection onto $v_y$ tends to zero, so $|\langle f,T_W f\rangle|\le R/2$ on taking limits of the corresponding quadratic-form estimate for $W_y$. This proves the norm bound by self-adjointness. A measure-preserving pullback acts as the original operator on the isometrically embedded space of functions measurable with respect to the projected coordinates, and as zero on its orthogonal complement, proving the final statement.
\end{proof}

\begin{theorem}[Sharp spectral stability of uniformly prime limits]\label{thm:upg-spectral-stability}
Let $U$ be any dense uniformly prime limit, and set $\delta=t(K_2,W)-t(K_2,U)$ and $\varepsilon=R-\lambda(U)$. Then $\varepsilon\ge0$, with equality precisely when $U$ is weakly isomorphic to $W$. There exist absolute constants $c,C>0$ such that, for $\delta>0$,
\[
 c\frac{\delta}{\log\log(e^e/\delta)}\le\varepsilon\le C\delta.
\]
The double-logarithmic loss in the lower bound is sharp, even within the class of limits of connected uniformly prime graphs. More precisely, in any representation $0\le U\le W$ after coupling, one has the two-sided estimate
\[
 \varepsilon\le \int (W-U)(z,z')v(z)v(z')\,d\nu(z)d\nu(z')\le C\varepsilon,
\]
where $v$ is the pulled-back Perron function from Lemma~\ref{lem:arithmetic-perron}.
\end{theorem}
\begin{proof}
Use Theorem~\ref{thm:upg-limit-class} and its coupled representation, and put $D=W-U$. By nonnegativity, for every unit function $h$,
$|\langle h,T_Uh\rangle|\le\langle |h|,T_W|h|\rangle\le R$. The same bound holds for $T_D$. Take a nonnegative unit top eigenfunction $f$ of $T_U$ (if $U=0$ take $f=v$); its existence follows from compactness of the integral operator and the variational principle applied to $|f|$. Put $\lambda=\lambda(U)$. Since $\langle f,T_W f\rangle\ge\lambda$, the gap in Lemma~\ref{lem:arithmetic-perron} gives
\[
 \frac R2(1-\langle v,f\rangle^2)\le\varepsilon,
 \qquad \|v-f\|_2^2\le4\varepsilon/R.
\]
The second bound uses $\langle v,f\rangle\ge0$. Writing $h=v-f$, we have
\[
 T_D f=T_W f-\lambda f=\varepsilon v-(T_W-\lambda I)h,
 \qquad \|T_D f\|_2\le\varepsilon+2R\|h\|_2.
\]
Also $0\le\langle f,T_D f\rangle\le\varepsilon$. Expanding the quadratic form at $v=f+h$ and using $\|T_D\|\le R$ yields
\[
 \langle v,T_Dv\rangle
 \le\varepsilon+2\|h\|_2(\varepsilon+2R\|h\|_2)+R\|h\|_2^2
 \ll\varepsilon,
\]
where $0\le\varepsilon\le R$. Conversely $\lambda\ge\langle v,T_Uv\rangle=R-\langle v,T_Dv\rangle$. This proves the two-sided weighted estimate. In particular $\varepsilon\le C_0^2\delta$.

On the support of $D$, the projected endpoints $x,y$ obey $x_py_p=0$ for every prime, so
\[
 v(x)v(y)\ge C_0^2\prod_{p:x_p+y_p>0}(1-1/p).
\]
The exponential-moment estimate in the proof of Theorem~\ref{thm:upg-motif-stability} shows that outside a set of pair measure at most $\delta/2$ the last product is bounded below by a positive constant times $1/L(\delta)$, where $L(\delta)=\log\log(e^e/\delta)$. Since $0\le D\le1$ and $\int D=\delta$, the weighted deficit is at least $c'\delta/L(\delta)$. The lower bound for $\varepsilon$ follows. Also $\delta=0$ implies equality of the coupled kernels almost everywhere; this and the lower bound prove the uniqueness assertion.

For sharpness take $A_y=\{x:x_p=1\text{ for all }p\le y\}$ and delete the edges of $W$ incident to $A_y$, obtaining $U_y$ as in Theorem~\ref{thm:upg-motif-stability}. Its deficit satisfies $\delta_y\asymp\mu(A_y)/\log y$ and $L(\delta_y)\sim\log y$. The set $A_y$ is independent, so the weighted deficit is exactly
\[
 \langle v,T_{W-U_y}v\rangle=2\int_{A_y}v(x)(T_Wv)(x)\,d\mu(x)
 =2R\int_{A_y}v(x)^2\,d\mu(x).
\]
On $A_y$ one has $v(x)\le C_0\prod_{p\le y}r_p\ll1/\log y$: indeed $\prod_{p\le y}r_p=\prod_{p\le y}(1-1/p)/R_y$ and $R_y\ge R>0$. Consequently $R-\lambda(U_y)\ll\mu(A_y)/(\log y)^2\asymp\delta_y/L(\delta_y)$. Combined with the lower bound already proved this establishes sharpness. The connected approximation assertion is Theorem~\ref{thm:upg-limit-class}.
\end{proof}

\begin{corollary}[Exact asymptotic spectral radius and finite stability]\label{cor:upg-spectral-radius}
Write $\rho(G)$ for the spectral radius of the adjacency matrix of a finite simple graph. Then
\[
 \lim_{N\to\infty}\frac1N\max_{|V(G)|=N,\ G\ {\rm uniformly\ prime}}\rho(G)
 =R=\prod_p\frac{p-1+\sqrt{(p-1)(p+3)}}{2p}
 =0.6784622524\ldots,
\]
with the same limit when connectivity is required. Uniformly over uniformly prime graphs of order $N$, if $\delta_G=\max\{0,t(K_2,W)-2|E(G)|/N^2\}$ then
\[
 c\frac{\delta_G}{L(\delta_G)}-o(1)\le R-\frac{\rho(G)}{N}
 \le C\delta_G+o(1),
\]
with the fraction set to zero at zero. Thus asymptotic spectral extremality and edge extremality are equivalent and imply convergence to $W$. The logarithmic loss is sharp in the limiting sense of Theorem~\ref{thm:upg-spectral-stability}.
\end{corollary}
\begin{proof}
For completeness, spectral radius is continuous under dense graph limit convergence. Indeed, for a graphon $V$ and $k\ge2$ the trace identity for the even cycle gives $t(C_{2k},V)=\sum_i\lambda_i(T_V)^{2k}$, so
\[
 \lambda(V)^{2k}\le t(C_{2k},V)\le\lambda(V)^{2k-2}\|T_V\|_{\rm HS}^2\le\lambda(V)^{2k-2}.
\]
For a convergent sequence of graphons apply these inequalities before taking the limit in the cycle densities, then let $k\to\infty$ to obtain convergence of their spectral radii. If the limit radius is zero, the first inequality alone suffices. For a graph $G$ the associated equal-block step graphon has radius $\rho(G)/|V(G)|$. Compactness and Theorem~\ref{thm:upg-limit-class} thus imply the uniform asymptotic inequalities by the same subsequence argument as Corollary~\ref{cor:upg-finite-motif-stability}. The connected approximation to $W$ gives equality in the asymptotic maximum. The numerical expansion of $R$ was computed by Zagier~\cite[Appendix C]{CoprimeQuantumChain2017}. The equivalence and convergence follow from stability and uniqueness; no effective rate for the uniform $o(1)$ is claimed.
\end{proof}

\subsection{The sparse threshold scale}

\begin{lemma}[Padding with isolated vertices]\label{lem:isolated-padding}
For each fixed $D\ge0$ there is a constant $C_D$ such that a graph $G$ on $N$ vertices whose induced subgraph on nonisolated vertices has order $n$ and is $D$-degenerate is uniformly prime whenever $N\ge C_D(n+1)$. If $G$ is a forest and $n>0$, a sufficient bound is $N\ge Cn$ for an absolute $C$.
\end{lemma}
\begin{proof}
The edgeless case is immediate. Otherwise adjoin one vertex adjacent to every vertex of the nonisolated subgraph $F$. This is connected and $(D+1)$-degenerate, since the new vertex can precede a degeneracy ordering of $F$. By Corollary~\ref{cor:degenerate-linear} it has a connected uniformly prime induced extension of order $N$ above the stated linear threshold. Delete every edge except those of $F$. The resulting graph is isomorphic to $G$ and is uniformly prime by spanning-subgraph closure. For a forest instead join the components of $F$ to form a tree on its original $n$ vertices, use the linear-order tree extension, and delete the connector and added edges.
\end{proof}

\begin{theorem}[Random uniform primality: threshold scale]\label{cor:sparse-random-up}
For the probability
\[P_{\rm UP}(N,p)=\Pr(G(N,p)\text{ is uniformly prime}),\]
we have
\[
 Np_N\to0\ \Longrightarrow\ P_{\rm UP}(N,p_N)\to1,
 \qquad
 Np_N\to\infty\ \Longrightarrow\ P_{\rm UP}(N,p_N)\to0.
\]
There is an absolute $c_0>0$ such that for every fixed $0<c\le c_0$ one has $P_{\rm UP}(N,c/N)\to1$, whereas $P_{\rm UP}(N,c/N)\to0$ for each fixed $c\ge8\log2$. Thus the threshold scale is $1/N$.
\end{theorem}
\begin{proof}
If $Np_N\to0$, the expected number of cycles is at most $\sum_{j\ge3}(Np_N)^j=o(1)$ and the expected number of edges is $\binom N2p_N=o(N)$. By Markov's inequality the number of nonisolated vertices is $o(N)$ in probability. The simultaneous forest and small-core event has probability tending to one, and Lemma~\ref{lem:isolated-padding} gives uniform primality. The upper assertion when $Np_N\to\infty$ is Corollary~\ref{cor:random-up}.

Let $p=c/N$ for a small fixed $0<c\le1$. If the graph is not 2-degenerate there is a subset of size $s\ge4$ spanning at least $\lceil3s/2\rceil$ edges. By the union bound its probability is at most
\[
 \sum_{s=4}^N\binom Ns\binom{\binom s2}{\lceil3s/2\rceil}(c/N)^{\lceil3s/2\rceil}
 \le\sum_{s=4}^N [e(ec/3)^{3/2}(s/N)^{1/2}]^s.
\]
The binomial bound follows from $\binom ab\le(ea/b)^b$ and $ec s/(3N)<1$. Choose $c_0$ small enough that $A=e(ec_0/3)^{3/2}<1/2$. Splitting the sum at $\sqrt N$ gives bounds by a geometric sum of $(AN^{-1/4})^s$ and one of $A^s$ respectively, both tending to zero. For fixed $c>0$, the edge count has mean $c(N-1)/2$ and variance at most its mean, hence is at most $cN$ with probability tending to one. Its nonisolated subgraph then has order $n\le2cN$ and degeneracy at most two with probability tending to one. Decreasing $c_0$ so that $C_2(2c_0N+1)\le N$ for large $N$, Lemma~\ref{lem:isolated-padding} applies.

Finally uniform primality requires an independent set of size $\lceil N/2\rceil$. For fixed $c$ the central binomial estimate and $1-c/N\le e^{-c/N}$ imply
\[
 P_{\rm UP}(N,c/N)\le\binom N{\lceil N/2\rceil}(1-c/N)^{\binom{\lceil N/2\rceil}{2}}
 \ll_c N^{-1/2}\exp(N(\log2-c/8)).
\]
This tends to zero for $c\ge8\log2$, including equality.
\end{proof}

Theorem~\ref{cor:sparse-random-up} determines the threshold scale. The next section gives explicit sufficient constant regimes rather than a sharp threshold constant. Uniform primality passes to spanning subgraphs, not necessarily to individual connected components, whose label intervals may be shorter. Lee~\cite[Theorem 7]{Lee2020Minimum} studies the distinct ordinary minimum coprime number for a fixed edge probability.

\section{Explicit constant regimes for random uniform primality}\label{nav:sec:explicit-random}
We first recall a padding observation. For the supercritical lower bound we shall instead label the large components first and pack repeated small bipartite components collectively.

\begin{lemma}[Componentwise isolated-vertex padding]\label{lem:component-padding}
Let the nontrivial components of a finite graph $G$ have orders $n_1,\ldots,n_t$, and let $I$ be the number of isolated vertices. Suppose the $i$th component has a uniformly prime induced extension of order $n_i+d_i$ for each $i$. If $\sum_i d_i\le I$, then $G$ is uniformly prime.
\end{lemma}
\begin{proof}
For each extension delete every edge involving its $d_i$ new vertices. The resulting graph is uniformly prime by spanning-subgraph closure and consists of the original component plus $d_i$ isolated vertices. A disjoint union of uniformly prime graphs is uniformly prime: partition an arbitrary interval into consecutive blocks of their respective orders, and use the uniformly prime labeling of each component on its block. Use the remaining $I-\sum_i d_i$ isolated vertices as singletons. This gives a labeling of $G$ on the entire arbitrary interval.
\end{proof}

\subsection{Packing bounded bipartite components}

The following packing works even after an arbitrary set of labels has been used. Pair the first $2\lfloor N/2\rfloor$ labels of an interval of length $N$ consecutively. A pair is intact if neither label has been used.

\begin{lemma}[Packing on intact pairs]\label{lem:intact-pairs}
Fix $K$ and $\epsilon>0$. Suppose there are $m$ intact pairs. For all sufficiently large $N$, any disjoint union of bipartite graphs of orders at most $K$ and total order at most $2m-\epsilon N$ admits an injective coprime labeling on the intact pairs. The threshold is uniform in the interval and in the choice of intact pairs.
\end{lemma}
\begin{proof}
It suffices to consider $0<\epsilon<1$. Choose an integer $y$ sufficiently large in terms of $K,\epsilon$ and put $Q=\prod_{p\le y}p$. Group intact pairs by the residue of their first label modulo $Q$. In each group, a first label and a second label have no common prime factor at most $y$. For a prime $p>y$ each of the two relevant residue classes contains at most $N/(Qp)+1$ multiples of $p$. Hence the number of noncoprime cross pairs in any group is at most
\[
 \sum_{y<p<N}\left(\frac{N}{Qp}+1\right)^2
 \le \frac{N^2}{Q^2y}+O(N\log N).
\]
Only primes below $N$ can divide a nonzero difference. The bound holds also after removing any pairs.

Whenever at least $\epsilon N/(4Q)$ intact pairs remain in a group, we can select $k\le K$ of them with every first label coprime to every second label. Indeed, in a uniform sample of $k$ distinct pairs each ordered pair of distinct indices is included with probability at most $2K^2/(\epsilon N/(4Q))^2$ for large $N$. Taking $y>64K^2/\epsilon^2$ makes the expected number of bad cross pairs less than one. The two members of a single pair are coprime.

Group the prescribed graphs by isomorphism type. Two copies of the same $k$-vertex graph fit on $k$ selected pairs by reversing the bipartition for the second copy. A single remaining copy uses at most $k$ pairs. There are only boundedly many types, so the total number of pairs consumed is at most $m-\epsilon N/2+O_K(1)$. At each step some group therefore meets the required size. This proves the lemma.
\end{proof}

\begin{corollary}\label{cor:bounded-bipartite-padding}
For every fixed $K$ and $\epsilon>0$, every sufficiently large graph with at least $\epsilon N$ isolated vertices and all remaining components bipartite of order at most $K$ is uniformly prime, where $N$ is its order.
\end{corollary}
\begin{proof}
Use Lemma~\ref{lem:intact-pairs} with slack $\epsilon/2$ and fill the unused labels with isolated vertices.
\end{proof}

\subsection{Embedding a component with a small core}

The $2$-core of a graph is the induced subgraph left by repeatedly deleting vertices of degree at most one. The following lemma applies to a union of components as well.

\begin{lemma}\label{lem:random-core-host}
For all sufficiently large $N$, a graph $F$ of order at most $0.31N$ whose $2$-core is $2$-degenerate and has at most $0.06N$ vertices admits an injective coprime labeling in every interval $I$ of length $N$.
\end{lemma}
\begin{proof}
In the coprimality graph $H_I$ successively remove vertices of current degree less than $0.31N$. More than $0.59N$ vertices survive. Otherwise, upon first reaching $\lfloor0.59N\rfloor$ vertices, the original edge count would be at most
\[
 \big(0.31\cdot0.41+0.59^2/2+o(1)\big)N^2=(0.30115+o(1))N^2,
\]
contrary to Theorem~\ref{thm:interval-triangle-free-extremum}.

Let $B$ consist of the labels coprime to $210$, put $b=\varphi(210)/210=8/35$, and set
\[
 w(x)=\sum_{7<p<N,\ p\mid x}1/p,\qquad S=\{x\in B:w(x)\le1/4\}.
\]
Here and below $p$ runs over primes. We have $|B|=bN+O(1)$, and $B$ contains $bN/p+O(1)$ multiples of each prime $p>7$, by counting the reduced classes modulo $210$ among the multipliers. Also
\[
 \sum_{p>7}p^{-2}\le
 \sum_{\substack{11\le j\le 210\\(j,210)=1}}j^{-2}+1/210<0.04.
\]
Thus $\sum_{x\in B}w(x)\le0.04bN+o(N)$ and $|S|\ge0.84bN-o(N)$. Each $x\in S$ has at most $N/4+o(N)$ distinct noncoprime partners in $I$, and at most $bN/4+o(N)$ in $B$, by summing the corresponding multiple counts and using $\pi(N)=o(N)$. No such $x$ can be removed in the degree deletion, since $0.59-0.25>0.31$.

Embed the $2$-core in $S$ in an order with at most two earlier neighbors per vertex. The number of candidates before excluding used labels is at least
$(0.84-2/4)bN-o(N)>0.06N$.
Restore the other vertices in reverse deletion order within the surviving graph. Each has at most one earlier neighbor and fewer than $0.31N$ labels have been used, so the minimum degree suffices.
\end{proof}

\begin{theorem}[A deterministic sufficient condition]\label{thm:residual-packing}
Fix $K$ and $\epsilon>0$. In a graph of order $N$ set aside all isolated vertices and all bipartite components of order at most $K$. Let $F$ be the union of the remaining components and write $f=|V(F)|$. Suppose $F$ satisfies the hypotheses of Lemma~\ref{lem:random-core-host} and the number of isolates is at least $f+\epsilon N$. Then the graph is uniformly prime for all sufficiently large $N$.
\end{theorem}
\begin{proof}
Label $F$ by Lemma~\ref{lem:random-core-host}. At most $f$ consecutive pairs have been touched, so at least $N-1-2f$ labels lie in intact pairs. The nontrivial components set aside need at most $N-2f-\epsilon N$ labels. Apply Lemma~\ref{lem:intact-pairs} with slack $\epsilon/2$ and assign the remaining labels to the isolates.
\end{proof}

\subsection{Pair-saving embeddings of the large components}

The intact-pair budget in Theorem~\ref{thm:residual-packing} can be improved by reserving pairs for terminal two-edge paths. A pendant two-edge path has vertices $a,v,w$ with edges $av,vw$, where $v$ has degree two and $w$ has degree one. We call a collection of such paths detachable if all the pairs $\{v,w\}$ are disjoint and no attachment vertex $a$ belongs to any of these pairs; the attachment vertices need not be distinct.

\begin{theorem}[Pair-saving sufficient condition]\label{thm:pair-saving-random}
Fix $K\ge4$. In a graph of order $N$, set aside the isolated vertices and all bipartite components of order at most $K$. Let $F$ be the union of the remaining components, let $f=|V(F)|$, let $C$ be its $2$-core, and let $\iota$ be the number of isolated vertices. Suppose
\[
 \begin{gathered}
 f\le0.372N,\qquad |V(C)|\le0.081N,\qquad C\text{ is }2\text{-degenerate},\\
 |\{v\in V(F)\setminus V(C):N_F(v)\cap V(C)\ne\varnothing\}|\le0.08N,\\
 \iota\ge0.286N,
 \end{gathered}
\]
and suppose $F$ contains a detachable collection of at least $\lfloor0.044N\rfloor$ pendant two-edge paths. Then the graph is uniformly prime for all sufficiently large $N$.
\end{theorem}
\begin{proof}
Write $M=\lfloor0.044N\rfloor$ and delete the last two vertices of each of $M$ such paths from $F$, forming $F'$. The $2$-core is unchanged, the number of remaining neighbors outside it does not increase, and $|V(F')|=f-2M\le0.284N+2$. We give an embedding valid on every interval $I$ of length $N$, reserving precisely the possibility of using an intact pair for each detached path.

Let $W$ be the induced subgraph of the interval coprimality host $H_I$ obtained by repeatedly removing vertices of current degree less than $0.373N$. More than $0.4N-O(1)$ vertices survive. Otherwise, upon first reaching $\lfloor0.4N\rfloor$ vertices, the original host edge coefficient would be at most
\[
 0.373(0.6)+0.4^2/2+o(1)=0.3038+o(1)<3/\pi^2,
\]
contrary to Theorem~\ref{thm:interval-triangle-free-extremum}. In particular $W$ has minimum degree at least $0.373N$.

For the core, let $B$ be the labels in $I$ coprime to $30030$, so $|B|=bN+O(1)$ with $b=192/1001$. Define
\[
 z(x)=\sum_{13<p<N,\,p\mid x}1/p,
 \qquad S=\{x\in B:z(x)\le0.1\}.
\]
For primes greater than thirteen the CRT count in $B$ is $bN/p+O(1)$, uniformly in $p,I$. The bound
\[
 \sum_{p>13}p^{-2}
 \le \sum_{17\le p\le97}p^{-2}+\frac1{194}<0.02
\]
follows by bounding the remaining prime sum by the odd integers from $99$ onwards and comparing with the integral from $97$ (with half the density). Hence $\sum_{x\in B}z(x)\le0.02bN+o(N)$ and $|S|\ge0.8bN-o(N)$. Each $x\in S$ has at most $0.1N+o(N)$ nonneighbors in $I$ and at most $0.1bN+o(N)$ nonneighbors in $B$, counting itself if necessary. Indeed every noncoprime distinct partner shares a prime below $N$, and summing the full-interval or CRT multiple counts introduces error $O(\pi(N))=o(N)$. In particular $x$ has at least $0.3N-o(N)$ neighbors in $W$, whether or not $x$ belongs to $W$.

Pair the first $2\lfloor N/2\rfloor$ labels consecutively. Independently reserve each such pair with probability $\theta=0.237$, and let $R$ be the set of its reserved labels. For any set of labels $A$, $|R\cap A|$ is a sum of independent variables with ranges of length at most two, and its expectation is $\theta |A|+O(1)$. By the bounded-differences inequality, for any predetermined family of $O(N)$ subsets of $I$, with probability tending to one
\[
 |R\cap A|=\theta |A|+O(N^{2/3})
\]
simultaneously for every member of the family. The exponential tail bound $2\exp(-\Omega(N^{1/3}))$ and the union bound show that the threshold is uniform in the interval and in the family. We fix such a reserve for the sets $S,W$, each neighborhood in $H_I$ and its intersection with $W$, and each set of nonneighbors in $B$ of a member of $S$. This is an existence argument for every interval separately.

Embed $C$ greedily in $S\setminus R$ in a degeneracy ordering. At each step at most two earlier neighbors must be respected. Before excluding used vertices the candidate set has size at least
\[
 (1-\theta)(0.8-2\cdot0.1)bN-o(N)>0.087N-o(N),
\]
which exceeds $|V(C)|$. Next label the vertices of $F'$ outside the core which are adjacent to the core, using $W\setminus R$. Each has exactly one neighbor in the core and no neighbors among other such vertices. This follows because the components outside the core are trees and each has at most one edge to the core: any path between two attachments or any cycle outside the core would survive the deletion of vertices of degree at most one. Each core label has at least $(1-\theta)0.3N-o(N)>0.228N-o(N)$ neighbors in $W\setminus R$. Throughout this step at most $0.081N+0.08N$ labels have been used, so it can be completed.

All other vertices of $F'$ can now be restored in rooted-tree order, with a root chosen arbitrarily for a component containing no core. Each nonroot has just one earlier neighbor, whose label belongs to $W\setminus R$. Every such label has at least
\[
 (1-\theta)0.373N-o(N)=0.284599N-o(N)
\]
neighbors in $W\setminus R$, more than $|V(F')|$ for large $N$. There are also enough vertices for any unconstrained root. Thus $F'$ is injectively and coprimely labeled without using any reserved label.

To restore a detached path, its already labeled attachment vertex has label in $S$ or $W$. In either case its full host degree is at least $0.373N-o(N)$. Our reserve therefore contains at least
\[
 \frac{\theta\cdot0.373}{2}N-o(N)=0.0442005N-o(N)
\]
pairs containing some neighbor of this label. At least one of these pairs is unused, even at the last of the $M$ restorations. Assign the chosen neighbor label to the degree-two vertex and its consecutive partner to the leaf. The restored path is coprimely labeled and uses exactly one fresh pair.

The number of touched consecutive pairs is now at most $|V(F')|+M=f-M$. Thus at least $N-1-2f+2M$ labels remain in intact pairs. The bounded bipartite components set aside require $N-f-\iota$ labels. The surplus of intact labels over this requirement is at least
\[
 \iota-f+2M-1\ge0.002N-3.
\]
Apply Lemma~\ref{lem:intact-pairs}, for instance with slack $0.001N$, and fill the unused labels with the isolated vertices. All estimates hold uniformly in $I$; hence the completed graph is uniformly prime.
\end{proof}

\subsection{The constant regimes}

\begin{theorem}[Elementary lower and first-moment upper regimes]\label{thm:random-explicit-regimes}
For fixed $c>0$ we have
\[
 \begin{array}{ll}
 \displaystyle\lim_{N\to\infty}P_{\rm UP}(N,c/N)=1,&0<c\le5/4,\\[3pt]
 \displaystyle\lim_{N\to\infty}P_{\rm UP}(N,c/N)=0,&c\ge461/100.
 \end{array}
\]
Here $P_{\rm UP}$ is the probability in Theorem~\ref{cor:sparse-random-up}. These conditions are explicit sufficient regimes, not a determination of a sharp threshold constant.
\end{theorem}
\begin{proof}
By spanning-subgraph closure the probability is nonincreasing in the edge probability. It suffices to prove the two endpoint statements.

\emph{Lower regime.} Set $c=5/4$. We use the local Poisson branching approximation (see also~\cite{JansonLuczakRucinski2000}). For any fixed radius the neighborhood of a uniform vertex converges in distribution to the corresponding neighborhood of a branching tree with independent Poisson$(c)$ offspring. Two distinct uniform roots give independent limits. Indeed, stop the breadth-first explorations after a fixed number $D$ of discovered vertices. While bounded in this way the new neighbor counts have conditional laws $\operatorname{Bin}(N-O(D),c/N)$ and the probability of a collision or an extra edge is $O_c(D^2/N)$. The truncation can be removed since the expected size through radius $j$ is at most $\sum_{i=0}^j c^i$ per root by counting paths. Thus the fraction of vertices with any fixed local property converges in probability to its limiting probability. This assertion also holds for nonnegative local statistics bounded by the root degree, by truncation: the expected empirical tail above a degree cutoff $D$ is bounded by $O_c(1/D)$ using the uniformly bounded second moment of the degrees, and Markov's inequality then lets $D\to\infty$.

Let $u_0=1$, $u_{j+1}=1-e^{-cu_j}$. These are the probabilities of reaching generation $j$, decreasing to the branching survival probability $\rho$. Since the recursion function is strictly concave, vanishes at zero and has slope $c>1$ there, testing the two endpoints gives $0.371<\rho<0.372$. Choose a fixed $K\ge4$ sufficiently large that the branching-tree probability of total order at most $K$ exceeds $0.628$. This is possible since the finite-tree probability is $1-\rho>0.628$. Being in a tree component of order at most $K$ is a local property. With probability tending to one fewer than $0.372N$ vertices lie outside these tree components, and at least $0.286N$ vertices are isolated since $e^{-c}>0.286$. In particular the order $f$ in Theorem~\ref{thm:pair-saving-random} is at most $0.372N$.

If a vertex of the full $2$-core has a tree neighborhood of radius $j+1$, two distinct branches from it must reach distance $j+1$, by following the core without immediate reversal. In the branching tree the numbers of such long branches and the remaining branches are independent Poisson variables with respective means $\lambda_j=cu_j$ and $c-\lambda_j$. The limiting probability of at least two long branches is $1-e^{-\lambda_j}(1+\lambda_j)$. Let $\lambda=c\rho$ and $k=1-e^{-\lambda}(1+\lambda)$. Since $k<0.080$, choosing $j$ sufficiently large gives with high probability at most $0.081N$ vertices in the full $2$-core (the nontree neighborhoods have vanishing fraction).

Each core vertex has at least two core neighbors. Hence the number of vertices outside the full core adjacent to the core is at most the sum of $(\deg(v)-2)$ over its vertices. We can upper bound this sum by the empirical statistic $(\deg(v)-2)_+$ on vertices having two long branches, plus the total degree of vertices with nontree neighborhoods. The latter divided by $N$ tends to zero in probability by Cauchy--Schwarz, since the fraction of such vertices tends to zero and the empirical second moment of the degrees is bounded in probability. The limit as $j\to\infty$ of the former expected statistic is
\[
 \mathbb E[(X+Y-2)\mathbf1_{X\ge2}]
 =\lambda(1-e^{-\lambda})+(c-\lambda-2)k
 =c\rho^2+(c-c\rho-2)k<0.077,
\]
where $X,Y$ are independent Poisson variables of means $\lambda,c-\lambda$. Taking a fixed sufficiently large $j$ and using the convergence of the degree-bounded statistic established above proves that the number of outside neighbors is at most $0.08N$ with probability tending to one. The core of any union of components and its outside neighbors in those components are contained in the corresponding full-graph sets.

We also have many detachable terminal paths. In the branching tree, the event that the root has one child, that child has one child, and that second child has descendants reaching generation $K$ below it has probability
\[
 (ce^{-c})^2u_K\ge(ce^{-c})^2\rho>0.047.
\]
It is witnessed by a fixed tree neighborhood. Thus with probability tending to one more than $0.046N$ distinct leaves give such terminal two-edge paths in the random graph. The witnessing component has order greater than $K$ and is therefore part of $F$. In a component of order greater than $K\ge4$, the removed pairs of any two such terminal paths cannot intersect, and an attachment vertex cannot be in another removed pair: the only possible conflicts give an isolated path component on three or four vertices. Consequently these paths form a detachable collection, and at least $\lfloor0.044N\rfloor$ are available.

Finally, the probability that some set of $4\le s\le0.081N$ vertices spans at least $\lceil3s/2\rceil$ edges is at most
\[
 \sum_{4\le s\le0.081N}
 \left[e(ec/3)^{3/2}(s/N)^{1/2}\right]^s=o(1).
\]
The binomial bound is the one used in Theorem~\ref{cor:sparse-random-up}; the base is less than $0.94$ throughout this sum and tends to zero uniformly for $s\le\sqrt N$. Thus the full core, when of order at most $0.081N$, is $2$-degenerate with probability tending to one. The numerical estimates just used can be obtained by bounding $e^x$ between its degree-twenty partial sum and that sum plus the geometric upper bound on the remaining positive tail: in particular $0.0794<k<0.080$, and
$c\rho^2+(c-c\rho-2)k\le c(0.372)^2+(c-c(0.371)-2)(0.0794)<0.077$. All the hypotheses of Theorem~\ref{thm:pair-saving-random} now hold with probability tending to one, as required.

\emph{Upper regime.} Set $c=461/100$, $p=c/N$. We incorporate the typical total edge count into the first-moment bound for maximum independent sets. If $G(N,p)$ is uniformly prime then it has an independent set of at least $\lceil N/2\rceil$ vertices. In addition, with probability tending to one the graph has at most $L=\lceil\log N\rceil$ triangles and at least $m_0=cN/2-N^{2/3}$ edges, by Markov's inequality for the triangle count and Chebyshev's inequality for the edge count.

Let $S$ be a maximum independent set of order $s\ge N/2$ in a graph with at most $L$ triangles. Every outside vertex has a neighbor in $S$. The outside vertices with just one neighbor in $S$ are partitioned according to that neighbor; each class must be a clique, since two nonadjacent vertices could replace their shared neighbor and increase $S$. A class of size $a$ supplies $\binom a2$ distinct triangles. Therefore the number of duplicate choices of sole neighbor beyond the first in each nonempty class is at most $L$.

For a fixed $S$, denote the event that it is independent, has no outside vertex with zero neighbors in it, and satisfies this duplicate bound by $\mathcal A_S$. To bound $\Pr_p(\mathcal A_S,e(G)\ge m_0)$ choose $z>1$ and use
\[
 \Pr_p(\mathcal A_S,e(G)\ge m_0)
 \le z^{-m_0}(1-p+pz)^{\binom N2}\Pr_{p'}(\mathcal A_S),
 \qquad p'=\frac{zp}{1-p+pz}.
\]
This identity before the inequality factor follows by multiplying each graph's Bernoulli probability by $z^{e(G)}$ and normalizing. Put
\[
 q_0=(1-p')^s,\qquad q_1=sp'(1-p')^{s-1},\qquad q_2=1-q_0-q_1.
\]
Conditional on the outside vertices with exactly one neighbor, those neighbors are independent uniform choices in $S$. If there are $\ell$ such vertices, the probability of satisfying the duplicate bound is at most
\[
 N^L\frac{(s)_{\max(0,\ell-L)}}{s^{\max(0,\ell-L)}}
 \le\exp\bigl(-\ell^2/(2s)+O((\log N)^2)\bigr).
\]
The first inequality selects a subset of distinct representatives; the second uses $\log(1-x)\le-x$ and $\ell\le N-s\le s$. For any fixed $v>0$, completing the square gives $-\ell^2/(2s)\le-v\ell+sv^2/2$. Summing over all choices of $\ell$, excluding degree-zero vertices, gives
\[
 \Pr_{p'}(\mathcal A_S)\le
 (1-p')^{\binom s2}\exp\bigl(sv^2/2+O((\log N)^2)\bigr)
 (q_2+q_1e^{-v})^{N-s}.
\]
Put $t=s/N$, $\kappa=cz$, $d_0=1-e^{-v}$,
$A(t)=1-e^{-\kappa t}(1+\kappa t d_0)$, and
$H(t)=-t\log t-(1-t)\log(1-t)$. Using $p'=cz/N+O(N^{-2})$, the previous bounds, summed over all $\binom Ns$ choices of $S$, give logarithmic upper bound
\[
 N\Phi(t)+O(N^{2/3}+(\log N)^2),\qquad
 \Phi(t)=H(t)+\frac c2(z-1-zt^2-\log z)
              +\frac{tv^2}{2}+(1-t)\log A(t).
\]
The error is uniform for $1/2\le t\le1$; in particular $q_2+q_1e^{-v}=A(t)+O(N^{-1})$ and $A(t)$ is bounded away from zero for the parameters below. The factor $-c\log z/2$ is exactly the contribution from imposing the typical total edge count.

Use $z=127/100$, $v=3/20$. Then $5.85<\kappa<6$, $d_0<0.15$, $e^{-\kappa t}<0.06$ on $[1/2,1]$, so $A(t)>0.88$, $-\log A(t)<0.2$, and $A'(t)<0.63$ there. Since $H'(t)\le0$ for $1/2\le t<1$,
\[
 \Phi'(t)\le-2.9+v^2/2+0.2+\frac{0.63}{2\cdot0.88}<0.
\]
At $t=1/2$, let $a=1-A(1/2)$. Elementary rational estimates give
$\log2<0.693148$, $\log z>0.239016$ and
$a>0.07536$ (using $e^{-\kappa/2}>0.053538$ and $d_0>0.139291$). For example, these follow by the exponential partial-sum bounds above and the first ten terms, with geometric remainder, of
$\log x=2\sum_{j\ge0}((x-1)/(x+1))^{2j+1}/(2j+1)$.
Writing $a_0=0.07536$ and using $\log(1-a)\le-a-a^2/2-a^3/3$ gives
\[
 \Phi(1/2)<
 0.693148+\frac c2(z-1-z/4-0.239016)+\frac{v^2}4
 -\frac12(a_0+a_0^2/2+a_0^3/3)<-0.0008.
\]
Thus $\sup_{1/2\le t\le1}\Phi(t)<-0.0008$. Summing over $s\ge N/2$ gives $o(1)$ for the existence of an eligible set on the typical edge-count and triangle events. Adding the exceptional probability proves that the independence obstruction excludes uniform primality with probability tending to one. This proves the upper assertion.
\end{proof}

The lower construction uses the arithmetic structure of uniformly prime labelings and does not require the giant component itself to be uniformly prime. The upper argument is a first-moment independence-number bound with exponential tilting and local optimality; it is not asserted to be optimal among general random-graph independence-number bounds.

\subsection{Kernel packing and the regime \texorpdfstring{$c\le1.70$}{c <= 1.70}}

The limitation of the preceding elementary lower bound is that labeling the large components can destroy approximately one consecutive pair per vertex, except for short detachable paths. We instead label a small set containing the branching vertices of the kernel, and pack the remaining entire bounded components subject to their attachment edges.

\begin{theorem}[Packing after deletion of a small set]\label{thm:random-kernel-packing}
Fix a positive integer $K$, a prime cutoff $y_0\ge2$, and constants $s,t,a,i,u>0$. Put
\[
 d=\prod_{p\le y_0}(1-1/p),\qquad T=\sum_{p>y_0}p^{-2},
\]
with products and sums over primes. Suppose
\begin{equation}\label{eq:kernel-packing-inequalities}
 \begin{split}
 s&<d(1-T/u-2u),\\
 \tfrac12-s-\tfrac t2&>4u,\qquad
 \tfrac12-s-\tfrac a2>2u,\qquad i>s .
 \end{split}
\end{equation}
Let $G$ have order $N$, and suppose a set $A\subseteq V(G)$ with $|A|\le sN$ induces a $2$-degenerate graph. Set aside at least $iN$ isolated vertices of $G$ outside $A$. Each remaining component of $G-A$ is bipartite, has order at most $K$, and has at most two edges to $A$. The total orders of the components with two such edges, and with one or two such edges, are at most $tN$ and $aN$, respectively. Then for all sufficiently large $N$, $G$ is uniformly prime. The sufficient order is independent of the particular graph and the starting label.
\end{theorem}
\begin{proof}
Fix an arbitrary length-$N$ interval $I$. Let $P=\prod_{p\le y_0}p$ and $B=\{x\in I:\gcd(x,P)=1\}$. Write
\[
 w(x)=\sum_{y_0<p<N,\,p\mid x}1/p,\qquad S=\{x\in B:w(x)\le u\}.
\]
By counting residue classes, $|B|=dN+O(1)$ and for every $p>y_0$ the count of multiples of $p$ in $B$ is $dN/p+O_P(1)$, uniformly in $I$ and $p$. Consequently $\sum_{x\in B}w(x)\le dNT+o(N)$, and
\[
 |S|\ge d(1-T/u)N-o(N).
\]
Any $x\in S$ has at most $uN+o(N)$ noncoprime distinct partners in $I$ and at most $duN+o(N)$ in $B$, since a common prime divides a nonzero difference of labels and hence is below $N$. These estimates follow by summing the multiple counts, with errors $O_P(\pi(N))=o(N)$ (or including the label itself at an extra cost of one). Label $A$ greedily from $S$ in a degeneracy ordering: at most two previously labeled neighbors must be respected, leaving at least $d(1-T/u-2u)N-o(N)$ candidates before excluding the used labels. The first inequality in~\eqref{eq:kernel-packing-inequalities} ensures success.

Pair the first $2\lfloor N/2\rfloor$ labels consecutively as in Lemma~\ref{lem:intact-pairs}. We will use the following consequence of its same-residue sampling argument: for any fixed $\delta>0$, if at least $\delta N$ intact pairs are eligible, then for all sufficiently large $N$ one can choose any prescribed number $k\le K$ of these pairs with every first label coprime to every second label among the chosen pairs. Indeed group the eligible pairs by the first-label residue modulo $Q=\prod_{p\le Y}p$ for a fixed large $Y$. Some group contains at least $\delta N/Q$ eligible pairs, and every cross pair of labels in this group avoids common primes at most $Y$. As in Lemma~\ref{lem:intact-pairs}, the number of bad ordered cross pairs of distinct indices in the group is at most $N^2/(Q^2Y)+O_Q(N\log N)$. A uniform sample of $k$ distinct pairs therefore has expected number of bad cross pairs at most $2K^2/(\delta^2Y)+o(1)$; take $Y>4K^2/\delta^2$. This establishes the consequence uniformly even when the eligible pairs depend on previously chosen labels.

Process the bounded components with two edges to $A$ first, grouping them by isomorphism type of their underlying bipartite graphs. For each pair of copies of the same $k$-vertex graph, declare an intact pair eligible if both its labels are coprime to every label at the attachment vertices in $A$ of both copies (at most four such labels). At most $4uN+o(N)$ intact pairs are thereby excluded, since each of the at most four attachment labels has at most $uN+o(N)$ noncoprime partners. Choose $k$ eligible pairs by the sampling consequence. Label the two copies on the $2k$ selected labels by complementary bipartitions, exactly as in Lemma~\ref{lem:intact-pairs}. All internal and attachment edges are coprime. For an unpaired last copy of any type, choose $k$ eligible pairs and use just the required labels; at most $O_K(1)$ extra pairs are consumed over the whole stage, since the number of types is bounded in terms of $K$. There are always at least
\[
 (\tfrac12-s-\tfrac t2)N-O_K(1)
\]
intact pairs before an operation: labeling $A$ destroyed at most $|A|$ pairs, and each paired operation consumes one pair per two vertices. By the second inequality in~\eqref{eq:kernel-packing-inequalities}, at least a fixed positive fraction of all pairs remain eligible for each operation.

Next proceed identically with the components having one edge to $A$. Now at most two attachment labels are involved in each operation, and the number of intact pairs before an operation is at least $(\tfrac12-s-\tfrac a2)N-O_K(1)$, so the third inequality provides the required eligible pairs. At the end of both stages, if $f$ is the total order of the attached components and $I_0$ is the number of set-aside isolates, the number of labels in intact pairs is at least $N-1-2|A|-f-O_K(1)$. The remaining nonisolated components have total order $N-|A|-f-I_0$, so the excess of intact labels is at least $(i-s)N-O_K(1)$. Lemma~\ref{lem:intact-pairs} labels them all, and the remaining labels go to the isolates. This proves the assertion on the arbitrary interval.
\end{proof}

\begin{theorem}[The random-graph lower regime at mean degree $17/10$]\label{thm:random-kernel-lower}
For every fixed $0<c\le17/10$,
\[
 \Pr\bigl(G(N,c/N)\text{ is uniformly prime}\bigr)\longrightarrow1
 \qquad(N\to\infty).
\]
\end{theorem}
\begin{proof}
It suffices by spanning-subgraph closure to prove this at $c=17/10$. Let $\rho\in(0,1)$ be the positive solution of $\rho=1-e^{-c\rho}$, set $\mu=c(1-\rho)$, $\lambda=c\rho=c-\mu$, and put
\[
 \beta=1-e^{-\lambda}(1+\lambda+\lambda^2/2).
\]
We use the standard giant-component size law $|C_1|/N\to\rho$ in probability and the contiguous kernel model of Ding, Lubetzky and Peres~\cite[Theorem~1]{DingLubetzkyPeres2014}. In that model the kernel consists of vertices of degree at least three in the $2$-core; their number divided by $N$ converges to $\beta$, by the Poisson degree description with parameter converging to $\lambda$. The kernel has $O(N)$ edges with high probability. The conditioning on the sum of the kernel degrees being even does not change these high-probability facts: conditional on a parameter in a fixed compact neighborhood of $\lambda>0$, both an odd contribution and an even contribution to that sum have probabilities bounded below, so the parity-conditioning event has probability tending to one half. Each edge of the kernel is replaced by a path whose length has geometric distribution with success parameter $1-\mu$, and independent Poisson$(\mu)$ Galton--Watson trees are attached at the vertices of the resulting $2$-core. The conjugate parameter satisfies $\mu<1$.

Let $A_0$ be the kernel vertices in the actual giant, i.e., the vertices of degree at least three in its $2$-core before suppressing degree-two vertices. After their deletion, each component of the giant is a tree with at most two edges to $A_0$. More precisely, a tree attached to a kernel vertex contributes components with one attachment edge, whereas the internal vertices of a subdivided kernel edge together with their attached trees form a single component with two attachment edges if it is nonempty. This description holds also when a kernel edge is a loop; its two ends may correspond to the same kernel vertex. All the required properties may be read in the contiguous model and transferred to the actual giant.

For completeness, we establish the two quantitative consequences of this description. Let $W$ be the total order of a Poisson$(\mu)$ Galton--Watson tree, including its root. Then $\mathbb E W=1/(1-\mu)$ and $\mathbb E W^2<\infty$. Conditional on the kernel, the trees attached at its vertices are independent copies of $W$. Therefore their total order, including the kernel vertices, is $(\beta/(1-\mu)+o(1))N$ in probability, by the weak law of large numbers and contiguity. Since the giant has order $(\rho+o(1))N$, the total order of two-attachment components after deletion of $A_0$ is at most
\[
 (\rho-\beta/(1-\mu)+o(1))N.
\]
All components of the giant after that deletion together have order $(\rho-\beta+o(1))N$.

Moreover, for any fixed $\epsilon>0$, by taking a sufficiently large fixed $K$ all components after deleting $A_0$ that have order greater than $K$ have total order at most $\epsilon N$ with high probability. Indeed a subdivided kernel edge with $L$ internal vertices contributes $\sum_{j=1}^L W_j$ vertices, where $L$ has the geometric-minus-one distribution and the $W_j$ are independent copies of $W$. This random variable has finite second moment. The total contribution of those edge components whose order exceeds $K$ is a sum of such truncated variables over $O(N)$ edges. The expectation of a single truncated contribution tends to zero as $K\to\infty$, and its variance is bounded; conditional on the kernel the independence gives the claimed bound in probability. At a kernel vertex it suffices to count the entire attached tree when its order exceeds $K$, giving the same bound by the finite second moment of $W$. Combining these two bounds and using contiguity proves the assertion for the giant. This argument uses a fixed $K$ followed by $N\to\infty$, not a uniform approximation for growing component types.

Outside the giant, with high probability all but $\epsilon N$ vertices belong to tree components of order at most a sufficiently large fixed $K$. For instance, the local Poisson branching limit gives a proportion arbitrarily close to $1-\rho$ in such tree components as $K$ increases, and the giant size law gives the remaining proportion $\rho$; the concentration of a fixed bounded-component count follows from the asymptotic independence of the neighborhoods of two uniformly chosen roots (see~\cite{JansonLuczakRucinski2000} and the proof of Theorem~\ref{thm:random-explicit-regimes}). The isolated-vertex proportion tends to $e^{-c}$ by its first and second moments. Finally, with high probability the graph has empty $3$-core and hence is $2$-degenerate: apply Pittel--Spencer--Wormald~\cite[Theorem~1]{PittelSpencerWormald1996} to $G(N,N)$ and couple using the fact that $G(N,17/(10N))$ has at most $N$ edges with high probability. Their threshold for the $3$-core is above two (already $\Pr(\operatorname{Poi}(x)\ge2)<x/2$ and their minimum formula give this strict inequality).

The following strict numerical bounds hold:
\[
 \begin{gathered}
 0.69118<\rho<0.69120,\quad
 0.115<\beta<0.1152,\quad e^{-c}>0.182,\\
 \rho-\frac{\beta}{1-\mu}<0.450,\quad \rho-\beta<0.577.
 \end{gathered}
\]
For example substitute the two rational endpoints into $1-e^{-c\rho}-\rho$, using the alternating exponential Taylor polynomials of degrees 21 and 22 as lower and upper bounds; the function has exactly one positive zero by strict concavity. The Poisson tail in the definition of $\beta$ is increasing in $\lambda$; the same rational bounds give the displayed inequalities.

In the actual graph take $A$ to consist of $A_0$, all whole components of the giant minus $A_0$ of order greater than $K$, and all components outside the giant except tree components of order at most $K$. Choose $K$ sufficiently large in the preceding fixed-cutoff bounds with $\epsilon=0.0003$. With high probability $|A|\le0.116N$ since $|A_0|/N\to\beta<0.1152$. Its induced graph is $2$-degenerate. Every remaining component has order at most $K$, is a tree, and touches $A$ in at most two edges: adding whole components does not create any new edges from $A$ to the surviving components. Their attached orders satisfy the two bounds $0.450N$ and $0.577N$ above, and at least $0.182N$ isolated vertices are outside $A$.

To apply Theorem~\ref{thm:random-kernel-packing}, take the exact rational parameters
\[
 y_0=31,\quad s=0.116,\quad t=0.450,\quad
 a=0.577,\quad i=0.182,\quad u=0.0395.
\]
Here $d=\prod_{p\le31}(1-1/p)>0.15285$ and
\[
 T=\sum_{p>31}p^{-2}<0.00622.
\]
The last inequality can be checked by trial division up to $20000$: there are $2251$ primes strictly between $31$ and $20000$, and the integer sum $\sum_{31<p\le20000}\lceil10^{12}/p^2\rceil$ equals $6191618118$. The remaining odd-integer tail is at most $1/(2\cdot19999)$ by the integral comparison. The supplementary script \texttt{anc/random/verify\_kernel\_packing.py} verifies these integer and rational inequalities, including the exponential bounds. Thus
\[
 \begin{split}
 d(1-T/u-2u)&>0.11670>s,\\
 1/2-s-t/2&=0.159>4u=0.158,\\
 1/2-s-a/2&=0.0955>2u=0.079,\qquad i>s .
 \end{split}
\]
All the deterministic hypotheses therefore hold with probability tending to one. This proves the theorem. Its construction controls every interval start; no union bound on possible starting labels is needed.
\end{proof}

The new bound uses the kernel decomposition rather than the full $2$-core as the initial labeled set. The elementary $5/4$ lower bound in Theorem~\ref{thm:random-explicit-regimes} uses neither the strictly supercritical contiguity theorem nor the sharp $3$-core threshold.

\subsection{Parity-sensitive attachment packing and the regime \texorpdfstring{$c\le1.82$}{c <= 1.82}}

We improve the lower regime by distinguishing the two positions of each intact pair, processing one-attachment components in two stages, and counting suitable kernel labels by a finite residue distribution rather than a single first-moment inequality.

\begin{lemma}[Two uniform bounds for the reciprocal-prime weight of labels]\label{lem:random-refined-weight}
For an arbitrary interval $I$ of $N$ consecutive positive integers define
\[
 B=\{x\in I:\gcd(x,\prod_{p\le13}p)=1\},\qquad
 w(x)=\sum_{13<p<N,\ p\mid x}\frac1p,
 \qquad d=\prod_{p\le13}(1-1/p).
\]
Then, uniformly in the interval start as $N\to\infty$,
\[
 \begin{split}
 |B|&=dN+O(1),\\
 |\{x\in B:w(x)>0.06\}|&\le(0.071d+o(1))N,\\
 |\{x\in B:w(x)>0.05\}|&\le(0.14d+o(1))N<0.027N
 \quad\text{for all sufficiently large }N.
 \end{split}
\]
\end{lemma}
\begin{proof}
Use a fixed prime cutoff $Y=1000$, a grid of denominator $g=100000$, and let $K=6000$ or $5000$ for the threshold $b=K/g$. In $B$, the divisibility indicators of the primes $13<p\le Y$ have, up to $o(N)$ in the counts, the product distribution of independent Bernoulli variables with probabilities $1/p$. This holds uniformly in the starting label by counting residue classes modulo the fixed product of primes at most $Y$. Round each reciprocal weight up to $\lceil g/p\rceil/g$ and cap the sum at $b$. The resulting distribution on grid indices $0\le j\le K$ has masses $M_j$ obtained by starting at zero, and for each such prime moving a proportion $1/p$ of the mass at index $j$ to $\min(K,j+\lceil g/p\rceil)$, leaving the remaining proportion in place.

For a fixed residue class modulo the product $Q$ of all primes at most $Y$, the sum of the weights from primes $Y<p<N$ over its labels is at most $NT_*/Q+o(N)$, uniformly in the class and start, where
\[
 T_* = \sum_{p>1000}p^{-2}<0.000148.
\]
Indeed the count for a prime $p$ is at most $N/(Qp)+1$, and the sum of reciprocal errors is $O(\log N)$. The tail bound follows by summing over primes up to $20000$ with upward rounding, then bounding the remaining terms by the odd-integer tail $1/39998$. Grouping the finitely many residue classes with the same rounded grid index and applying Markov's inequality to the tail, the relative proportion in $B$ of labels with $w(x)>b$ is at most
\[
 M_K+\sum_{j=0}^{K-1} M_j\min\left(1,\frac{0.000148}{b-j/g}\right)+o(1).
 \tag{\ref{lem:random-refined-weight}a}\label{eq:random-refined-bad}
\]
For the capped state all its mass is allowed to be bad; in an uncapped state the actual partial weight is at most $j/g$. This explains the bound even at exact grid boundaries.

The finite rational verification in \texttt{anc/random/verify\_kernel\_packing\_182.py} implements the recurrence with masses enclosed from above in units of $10^{-18}$. Each multiplication by $1/p$ or $1-1/p$ is rounded upwards, and the contributions to each new bin are added; the capped bin retains all its previous mass. Hence every stored mass is an upper bound by induction. Taking the ceiling also in each term of~\eqref{eq:random-refined-bad}, the upper bounds are less than $0.070544$ for $b=0.06$ and $0.138065$ for $b=0.05$ (in particular less than $0.071$ and $0.14$). The script verifies the weaker rational inequalities used here, with the prime tail checked by trial division and an integer reciprocal-square sum. Since $0.14d<0.027$, the claimed bounds follow. No upper bound on the starting label enters the argument.
\end{proof}

\begin{theorem}[The random-graph lower regime at mean degree $91/50$]\label{thm:random-kernel-lower-182}
For every fixed $0<c\le91/50=1.82$,
\[
 \boxed{\displaystyle
 \Pr\bigl(G(N,c/N)\text{ is uniformly prime}\bigr)\longrightarrow1.}
\]
\end{theorem}
\begin{proof}
By spanning-subgraph closure it suffices to prove the assertion at $c=91/50$. Use the giant-component parameters $\rho,\mu,\lambda,\beta$ and the kernel description of Theorem~\ref{thm:random-kernel-lower}, now at this value of $c$. In particular $\rho=1-e^{-c\rho}>0$, $\mu=c(1-\rho)<1$, $\lambda=c\rho$, and $\beta=1-e^{-\lambda}(1+\lambda+\lambda^2/2)$.

\emph{Graph properties.}
By the same fixed-cutoff argument used in that theorem, with probability tending to one there is a set $A$ consisting of the kernel vertices $A_0$ of the giant, the whole components of the giant minus $A_0$ of order greater than a sufficiently large fixed $K$, and those components outside the giant which are not trees of order at most $K$. Choose $K$ so that the contributions to $|A|$ from the last two classes are each at most $0.0001N$ with high probability. The remaining components outside $A$ are trees of order at most $K$ and have at most two attachment edges to $A$. The whole graph is $2$-degenerate with high probability by the same $3$-core threshold and coupling to $G(N,N)$, since $c<2$. The numerical bounds
\[
 \begin{gathered}
 0.739864<\rho<0.739866,\quad
 0.15373<\beta<0.15375,\quad e^{-c}>0.1619,\\
 \rho-\beta/(1-\mu)<0.4482,\qquad
 \rho-\beta<0.5864,\qquad
 \beta(1-e^{-\mu})>0.0578
 \end{gathered}
\]
follow by rational exponential bounds using the alternating Taylor polynomials of degrees 21 and 22, as checked by the supplementary verifier. Define
\[
 s=0.1542,\quad t=0.4482,\quad a=0.5864,\quad i=0.1619.
\]
We thus have $|A|\le sN$, at least $iN$ isolated vertices outside $A$, total order at most $tN$ in two-attachment components and total order at most $aN$ in all attached components, with probability tending to one. We also need the following additional property: more than $0.0577N$ distinct vertices of $A_0$ have a surviving component with exactly one attachment edge to that vertex. In the contiguous model the tree attached at each kernel vertex has an independent Poisson$(\mu)$ offspring number at its root. The proportion of kernel vertices with at least one child, relative to $N$, therefore converges in probability to $\beta(1-e^{-\mu})>0.0578$. A root that originally had such a child but loses all its one-attachment components in the enlargement of $A_0$ consumes at least one vertex among the at most $0.0001N$ added giant vertices. This proves the additional property, transferred to the actual giant by contiguity. Henceforth fix a graph for which all these properties hold.

\emph{Kernel labels.}
Fix any length-$N$ interval $I$. Use the set $B$ and weights of Lemma~\ref{lem:random-refined-weight}, putting $u=0.06$ and $v=0.05$, and let $S=\{x\in B:w(x)\le u\}$. By that lemma $|S|\ge d(1-0.071)N-o(N)$. For $x\in S$, the number of noncoprime distinct partners in $B$ is at most $d w(x)N+o(N)$, uniformly in the interval and $x$: each prime $13<p<N$ dividing $x$ contributes at most $dN/p+O(1)$ by residue counting, with total error $O(\pi(N))=o(N)$. Larger primes cannot divide the difference of distinct labels. Label $A$ greedily in a degeneracy ordering, always using an unused label from $S$. At most two earlier neighbors impose coprimality constraints. The number of available candidates before subtracting the used labels is at least
\[
 d(1-0.071-2u)N-o(N)>sN,
\]
by the exact rational inequality in the verifier. The greedy labeling succeeds.

Call a root label light if its weight is at most $v$; the other used root labels have weight between $v$ and $u$. There are fewer than $0.027N$ labels of the latter kind by Lemma~\ref{lem:random-refined-weight}. It follows from the additional graph property that more than $0.0577N-0.027N>0.030N$ distinct kernel vertices with surviving one-attachment components have light labels. Each contributes at least one vertex to a distinct one-attachment component with a light attachment label. Consequently these light components have total order at least $lN$, where $l=0.030$. This holds for every choice of the greedy labeling.

\emph{Parity-sensitive packing.}
Pair consecutive labels as in Lemma~\ref{lem:intact-pairs} and keep intact pairs. Initially at most $|A|$ such pairs have been destroyed by the kernel labeling. For any already assigned root label $x\in S$, coprimality with a \emph{specified position} (first or second) of an intact pair fails on at most $w(x)N/2+o(N)$ pairs. Indeed $x$ is coprime to two, and for every prime $p>13$ dividing $x$ the specified position varies along a progression with difference two, having at most $N/(2p)+1$ multiples of $p$. The error sum is again $o(N)$. This is half the upper loss from requiring both positions of a pair to be coprime to $x$.

Within any stage, group the bounded components by isomorphism type of their underlying graph. Two copies of one $k$-vertex type use $k$ consecutive pairs as in Lemma~\ref{lem:intact-pairs}: assign the first copy its two bipartition classes in opposite positions, and the second copy the reversed positions under a fixed isomorphism. Once these bipartitions and the isomorphism are fixed, each attachment edge prescribes coprimality of its assigned root label only with one specified position of the pair for its attached vertex. We may impose this same specified-position condition on every candidate pair, for each of the attachment edges of both copies. A single component left over within its type uses at most $k$ pairs; the total number of extra pairs used by such remainders across the three stages is $O_K(1)$.

Whenever a positive fraction of all pairs remain eligible for the operation, we can select the required $k$ pairs with every first label coprime to every second label among them. This is precisely the residue sampling consequence in the proof of Theorem~\ref{thm:random-kernel-packing} (or the proof of Lemma~\ref{lem:intact-pairs}, restricted to the eligible pairs). All internal edges and all specified attachment edges then receive coprime labels. Process the attached components in this order:
\begin{enumerate}
\item All two-attachment components, up to total order $tN$. There are at most four specified-position conditions per paired operation, each of weight at most $u$, hence at most $2uN+o(N)$ ineligible pairs. Before an operation at least $(1/2-s-t/2)N-O_K(1)$ intact pairs remain.
\item All one-attachment components whose root labels are not light. Before an operation the total attached order already processed is at most $(a-l)N$, since the light components have not yet been used. Two conditions per operation exclude at most $uN+o(N)$ pairs, whereas at least $(1/2-s-(a-l)/2)N-O_K(1)$ intact pairs remain.
\item All light one-attachment components. Now the excluded-pair count is at most $vN+o(N)$, and the intact-pair count is at least $(1/2-s-a/2)N-O_K(1)$.
\end{enumerate}
All required margins are strictly positive:
\[
 \tfrac12-s-\tfrac t2=0.1217>2u,\quad
 \tfrac12-s-\tfrac{a-l}2=0.0676>u,\quad
 \tfrac12-s-\tfrac a2=0.0526>v .
\]
Thus each operation has a fixed positive fraction of eligible pairs for sufficiently large $N$, uniformly in the previous assignments. At the end the same surplus calculation as in Theorem~\ref{thm:random-kernel-packing} applies: after accounting for the attached vertices, the intact labels exceed the number of remaining nonisolated vertices by at least $(i-s)N-O_K(1)$, which is linear and positive. Pack their bounded tree components using Lemma~\ref{lem:intact-pairs}, and assign the unused labels to the set-aside isolated vertices. This labels the entire graph coprimely on $I$. The bounds are uniform for every start, establishing uniform primality on the indicated high-probability graph event.
\end{proof}

\subsection{Degree-conditioned exclusion at a smaller constant}

The preceding upper bound conditions on the total number of edges. Conditioning on the entire degree profile and retaining a leaf constraint gives a stronger estimate, including an exponential rate. The argument uses the elementary uniform pairing model for a prescribed degree sequence.

\begin{lemma}[A degree-conditioned bound for large independent sets]\label{lem:degree-conditioned-independent}
Let $d_1,\ldots,d_N$ be nonnegative degrees with even sum $L>0$, and pair the $L$ distinguishable half-edges uniformly. For $s\ge N/2$ and $0\le j\le L/2$, let $Z_{s,j}$ count independent dominating sets of $s$ vertices having degree sum $j$ and containing all but at most $qN$ degree-one vertices. For $z\ge1$, $u,y>0$ and $0<w\le1$, put
\[
 P_d=z u^d+B_d(y,w),\qquad
 B_d(y,w)=
 \begin{cases}
 yw,&d=1,\\
 (1+y)^d-1,&d\ne1.
 \end{cases}
\]
Then
\[
 \mathbb E Z_{s,j}\le
 \frac{j!(L-2j-1)!!}{(L-1)!!}
 z^{-s}(uy)^{-j}w^{-qN}\prod_{i=1}^N P_{d_i}.
\]
Here $(-1)!!=1$, and $q\ge0$.
\end{lemma}
\begin{proof}
For a fixed independent set $S$ of degree sum $j$, all its $j$ half-edges must be paired to distinct outside half-edges. Domination requires at least one selected half-edge at each outside vertex. At an outside vertex of degree $d$, the polynomial $(1+y)^d-1$ counts the possible nonempty subsets by size; give it the extra weight $w$ if $d=1$. At a vertex in $S$ use the factor $zu^d$. Expanding $\prod_i P_{d_i}$ therefore counts the choices of $S$ and the outside half-edges with weights $z^s u^j y^j w^r$, where $r$ is the number of outside degree-one vertices. Restricting to $r\le qN$ bounds their unweighted count by $z^{-s}(uy)^{-j}w^{-qN}\prod_i P_{d_i}$. For each such choice the $j$ internal half-edges can be bijectively paired to the selected outside half-edges in $j!$ ways; the other $L-2j$ half-edges have $(L-2j-1)!!$ pairings. Divide by $(L-1)!!$. If $j>L/2$ the set cannot be independent.
\end{proof}

\begin{theorem}[Exponential exclusion in the sparse random graph]\label{thm:random-degree-exclusion}
There is an absolute $\eta>0$ such that, for $c\ge87/20$ and $N$ sufficiently large with $c/N\le1$,
\[
 \Pr\bigl(\alpha(G(N,c/N))\ge\lceil N/2\rceil\bigr)
 \le e^{-\eta N}.
\]
Consequently
\[
 P_{\rm UP}(N,c/N)\le e^{-\eta N}
 \qquad(c\ge87/20).
\]
For each fixed $c\ge87/20$ this has the optimal exponential order, in the sense that $-\log P_{\rm UP}(N,c/N)=\Theta_c(N)$.
\end{theorem}
\begin{proof}
Write $c_0=87/20=4.35$ and $q_0=37/100000$. In a simple graph there is a maximum independent set containing every leaf except one endpoint of each isolated edge. Indeed, choose a maximum independent set with the greatest number of leaves. If an omitted leaf is in a component other than an isolated edge, its neighbor has degree at least two and belongs to the set (otherwise add the leaf). Replacing that neighbor by the leaf contradicts the secondary maximization. A maximum independent set is always dominating. Thus when $\alpha\ge\lceil N/2\rceil$ and the number of isolated-edge components is at most $q_0N$, at least one of the events counted in Lemma~\ref{lem:degree-conditioned-independent} occurs.

First use a uniform graph with $m$ edges, for $2m/N$ in a sufficiently small fixed neighborhood of $c_0$. Generate a multigraph by independently sampling the $L=2m$ endpoints uniformly from the vertex set and grouping them into consecutive pairs. Conditioned on the degree sequence, this is the uniform half-edge pairing model, since all placements of the distinguishable half-edges into endpoint positions are equally likely. The probability of simplicity is
\[
 (1-1/N)^m\prod_{a=0}^{m-1}\left(1-\frac{a}{\binom N2}\right),
\]
which is bounded away from zero for $m=O(N)$. Given simplicity the resulting graph is uniform on the $m$-edge simple graphs.

The expected number of isolated-edge components in the endpoint model is
\[
 \binom N2 m\frac{2}{N^2}(1-2/N)^{2(m-1)}.
\]
For $2m/N\to c$ this divided by $N$ tends to $ce^{-2c}/2$. At $c=c_0$ this is strictly less than $q_0$. Changing one endpoint removes and adds an edge and hence changes this count by at most four: addition or deletion of a single edge affects at most two isolated-edge components. Bounded differences and continuity therefore give probability $1-e^{-\Omega(N)}$ of the desired leaf quota uniformly for $2m/N$ sufficiently close to $c_0$.

Write $x=j/L\in[0,1/2]$. Stirling's formula, including the cases $j=0,L/2$ by the conventions $0\log0=0$ and $(-1)!!=1$, gives uniformly
\[
 \log\frac{j!(L-2j-1)!!}{(L-1)!!}
 =L\phi(x)+O(\log(2L)),\quad
 \phi(x)=x\log x+(1/2-x)\log(1-2x).
\]
Since $z\ge1$, use $z^{-s}\le z^{-N/2}$ in Lemma~\ref{lem:degree-conditioned-independent}. The conditional logarithmic bound divided by $N$, at the typical Poisson degree profile of mean $c$, is
\begin{equation}\label{eq:random-degree-exponent}
 \Psi_c(x;z,u,y,w)=
 c\bigl(\phi(x)-x\log(uy)\bigr)-\tfrac12\log z-q_0\log w
 +\sum_{d\ge0}e^{-c}\frac{c^d}{d!}\log P_d.
\end{equation}
More precisely, for each fixed positive parameter tuple used below, $N^{-1}\sum_i\log P_{d_i}$ differs from the sum in~\eqref{eq:random-degree-exponent} by at most any prescribed fixed tolerance with probability $1-e^{-\Omega(N)}$ for $L/N$ in the stated neighborhood. To see this, the function $d\mapsto\log P_d$ has bounded successive differences: for $d\ge2$, the successive ratio of $zu^d$ is $u$, and that of $(1+y)^d-1$ is bounded above by $2+y$ and below by $1+y$; the two exceptional small differences are finite. Changing an endpoint changes at most two degrees by one. Bounded differences thus gives the claimed exponential concentration about the expectation, which is the expectation on $\operatorname{Bin}(L,1/N)$. This converges to the Poisson expectation, uniformly for $L/N$ in a compact positive interval. For example, truncate at a fixed degree and use the uniformly bounded second moment to control the tail of this at-most-linear function before taking the limit. These Poisson expectations are continuous functions of the mean by the same tail bound.

Here are four parameter choices, with the decimal entries regarded as exact rationals. For each row, use its parameters over its closed $x$-interval.
\[
\begin{array}{ccrrrr}
\toprule
x_{\min}&x_{\max}&z&u&y&w\\\midrule
0&0.3373&6067.8566&0.2290&0.8571&1\\
0.3373&0.3637&32.2662&0.9632&1.2183&0.1693\\
0.3637&0.3944&18.4250&1.1651&1.3482&0.1056\\
0.3944&0.5&3.4296&2.4542&2.3398&0.0239\\
\bottomrule
\end{array}
\]
For fixed parameters, $\Psi_{c_0}$ is convex in $x$: on the interior,
$\phi''(x)=1/x+2/(1-2x)>0$, and it extends continuously to the endpoints. It therefore suffices to bound its two endpoints in each row. Direct rational bounds give, respectively, the following strict upper bounds at the two endpoints:
\[
\begin{array}{c|rr}
 &x_{\min}&x_{\max}\\\hline
1&-0.00140&-0.00154\\
2&-0.00073&-0.00072\\
3&-0.00070&-0.00070\\
4&-0.01753&-0.01753
\end{array}
\]
In particular $\Psi_{c_0}<-0.0006$ throughout the four intervals. For completeness, the rational evaluation uses terms through $d=30$ in~\eqref{eq:random-degree-exponent}. With $A=\max(1,u,1+y)$ and $p_{31}=e^{-c_0}c_0^{31}/31!$, an upper bound on the omitted sum is
\[
 p_{31}\left(\frac{\log(z+1)}{1-r}
 +\log A\left(\frac{31}{1-r}+\frac r{(1-r)^2}\right)\right),
 \qquad r=c_0/32.
\]
Indeed $P_d\le(z+1)A^d$ and each successive Poisson mass in that tail is at most $r$ times the preceding mass. Evaluate $e^{-c_0}$ between the reciprocals of the degree-sixty exponential sum and that sum plus its geometric tail upper bound; use the same procedure for $e^{-2c_0}$. For logarithms of positive rationals reduce by powers of two to $[1,2]$, then for $t=(v-1)/(v+1)$ use the first fourteen terms of
$\log v=2\sum_{a\ge0}t^{2a+1}/(2a+1)$ and remainder at most $2t^{29}/(29(1-t^2))$. This also evaluates $\log2$. The supplementary rational-arithmetic verifier \texttt{anc/random/verify\_degree\_bound.py} checks all eight endpoint bounds with margin $0.0006$ and the strict leaf quota; the inequalities do not rely on optimization or floating-point rounding.

By compactness and continuity, after decreasing the neighborhood of $c_0$ if necessary, all the same parameter choices bound $\Psi_c$ above by $-0.0005$ on their intervals throughout that neighborhood. Use a fixed sufficiently small tolerance in the degree-profile concentration estimate. With probability $1-e^{-\Omega(N)}$ over the endpoint degrees, Lemma~\ref{lem:degree-conditioned-independent} then bounds the conditional expectation for every allowed $(s,j)$ by $e^{-0.0003N}$ for all sufficiently large $N$. There are only $O(N^2)$ such pairs. Markov's inequality, the exponentially small exceptional degree-profile and leaf-quota probabilities, and conditioning on simplicity prove an exponentially small bound for the uniform $m$-edge graph, uniformly in this neighborhood.

For $G(N,c_0/N)$ the edge count lies in that neighborhood with probability $1-e^{-\Omega(N)}$ by a binomial Chernoff bound. Condition on the edge count to obtain the exponential exclusion there. Coupling by adding edges gives the same bound for all $c\ge c_0$ for which $c/N\le1$, since the independence number cannot increase. Uniform primality requires an independent set of size $\lceil N/2\rceil$, by the interval with that many even labels. Finally, for any fixed $c$ the edgeless graph has probability $(1-c/N)^{\binom N2}=\exp(-cN/2+O_c(1))$ and is uniformly prime. This proves the asserted exponential order.
\end{proof}

\subsection{A leaf-reduced independence bound with random priorities}

The degree-conditioned argument can be strengthened structurally by removing all available leaf--neighbor pairs, and then counting independent sets in the remaining core subject to a one-vertex exchange condition. The resulting bound uses the following general pairing lemma.

\begin{lemma}[Priority-weighted independent-set bound]\label{lem:random-priority-bound}
Let $d_1,\ldots,d_v$ be degrees at least two, of even sum $L$. Pair the $L$ distinguishable half-edges uniformly and independently assign each vertex an independent continuous uniform priority. Let $Z_{s,j,k}$ count independent dominating sets $S$ with $s$ vertices, degree sum $j$, and exactly $k$ outside vertices having one half-edge paired into $S$, with the additional condition that each such outside vertex has larger priority than its neighbor in $S$. For $0\le k\le j\le L/2$, $z\ge1$ and $u,y,t,b>0$, put
\[
 A_d(t)=\sum_{a=0}^d\binom da\frac{t^a}{a+1},
 \qquad B_d(y,b)=dyb+\sum_{a=2}^d\binom da y^a,
 \qquad P_d=zu^dA_d(t)+B_d(y,b).
\]
Then
\begin{equation}\label{eq:priority-pairing}
 \mathbb E Z_{s,j,k}\le
 \frac{k!(j-k)!(L-2j-1)!!}{(L-1)!!}
 z^{-s}(uy)^{-j}(tb)^{-k}\prod_{i=1}^vP_{d_i}.
\end{equation}
In particular, on simple realizations, if the independence number is at least $s_0v$, there is a set counted by some $Z_{s,j,k}$ with $s\ge s_0v$.
\end{lemma}
\begin{proof}
In a simple graph choose a maximum independent set minimizing the sum of its priorities. It is dominating. If $w\notin S$ has the sole neighbor $u_0$ in $S$, exchanging $u_0$ with $w$ preserves cardinality; hence the priority of $u_0$ is smaller than that of $w$, almost surely.

For the pairing count, choose the $j$ half-edges outside $S$ which must be paired to $S$, requiring at least one at every outside vertex. Those outside vertices having exactly one chosen half-edge supply $k$ distinguished half-edges. At each vertex in $S$, mark the half-edges to be paired to these distinguished ones. If there are $a$ marks at this vertex, satisfaction of all its priority comparisons has probability $1/(a+1)$ by exchangeability of the continuous priorities. These comparisons concern disjoint vertex sets for different vertices of $S$, since each distinguished outside vertex has exactly one half-edge going into $S$. Their probabilities therefore multiply. The marked and unmarked half-edges of $S$ can be matched to the appropriate outside half-edges in $k!$ and $(j-k)!$ ways; the other $L-2j$ half-edges pair freely. The weighted enumeration of the choices is the coefficient of $z^su^jy^jt^kb^k$ in $\prod_i P_{d_i}$, with $A_d$ incorporating the priority probability, and $B_d$ incorporating the two possible types of outside vertex. Bounding this nonnegative coefficient by the evaluation at positive parameters divided by the monomial, and dividing the number of pairings by $(L-1)!!$, proves the claim. The counting bound also holds without simplicity, with the stated half-edge convention; the maximum-set implication is only needed on simple graphs.
\end{proof}

\begin{theorem}[Exponential exclusion at mean degree four]\label{thm:random-core-exclusion}
There is an absolute $\eta>0$ such that, for all $c\ge4$ and all sufficiently large $N$ with $c/N\le1$,
\[
 \Pr\bigl(\alpha(G(N,c/N))\ge\lceil N/2\rceil\bigr)
 \le e^{-\eta N}.
\]
In particular $P_{\rm UP}(N,c/N)\le e^{-\eta N}$, and for each fixed $c\ge4$ we have $-\log P_{\rm UP}(N,c/N)=\Theta_c(N)$.
\end{theorem}
\begin{proof}
\emph{Leaf reduction.}
For any simple graph $G$, repeatedly remove an isolated vertex, or remove a leaf together with its sole neighbor, until a (possibly empty) graph $H$ of minimum degree at least two remains. Let $I$ be the total number of isolated vertices removed, and $v=|V(H)|$. Each isolated vertex increases the original independence number by one relative to the reduced graph, and a leaf--neighbor pair does so as well: some maximum independent set contains the leaf and not its neighbor, by exchanging the neighbor for the leaf if necessary. Thus, exactly,
\begin{equation}\label{eq:core-independence}
 \alpha(G)=\frac{N+I-v}{2}+\alpha(H).
\end{equation}
This is the independence-number counterpart of the classical first phase of the Karp--Sipser algorithm (see~\cite{KarpSipser1981,AronsonFriezePittel1998,GamarnikNowickiSwirszcz2006}).

Initially take the uniform endpoint multigraph with $2N$ edges, later conditioning on simplicity as in Theorem~\ref{thm:random-degree-exclusion}. Run the first phase of Karp--Sipser, using a uniformly chosen leaf at each step; discard isolated vertices, and let $L$ be the number of half-edges of the final nonisolated core. Let $a$ be the smallest nonnegative root of $x=4\exp(-4e^{-x})$, put $b=4e^{-a}$, and set $\lambda=b-a$. The supercritical first-phase limits of Aronson, Frieze and Pittel~\cite{AronsonFriezePittel1998} give convergence in probability
\begin{equation}\label{eq:priority-core-limits}
 \frac vN\longrightarrow h=\frac{\lambda(1-a)}{4},\qquad
 \frac LN\longrightarrow \frac{\lambda^2}{4},\qquad
 \frac IN\longrightarrow i=\frac{a+b+ab}{4}-1.
\end{equation}
Here $I=N-v-2J$ where $J$ is the number of leaf--neighbor deletions; the relation holds even in the endpoint model. For clarity, the limits follow from the terminal parameter $z^*=b-a$ in their equations (35)--(36), (48)--(49), and the first-phase concentration in Section 5.2. At that parameter $\beta=b/4$, $\log\beta=-a$, so that $J/N\to1-b/4-a^2/8$ and $v/N\to e^{-\lambda}(e^\lambda-1-\lambda)b/4$. The latter equals $h$ because $be^{-\lambda}=a$. These limits also agree with the core formulas of Bauer and Golinelli~\cite{BauerGolinelli2001}. Conditional on the final core degree sequence, the core is a uniform pairing: this is the endpoint-sequence uniformity at the first-phase stopping time in Lemma 2 and Corollary 2 of~\cite{AronsonFriezePittel1998}. Their Lemma 4 states that conditional on $v,L$ the degrees (on the nonisolated vertex set) have the law of independent Poisson variables truncated below two, conditioned on their sum being $L$, with parameter chosen to give mean $L/v$. Since the truncated mean $\lambda(e^\lambda-1)/(e^\lambda-1-\lambda)=\lambda/(1-a)$ is strictly increasing in $\lambda$ (its derivative is the variance divided by $\lambda$), equations~\eqref{eq:priority-core-limits} imply convergence of this parameter to $\lambda$. The probability of the specified sum is of order $v^{-1/2}$, by their equation (5). Exponential concentration for the unconditioned fixed-degree frequencies therefore also yields conditional convergence in probability of each frequency. Thus the empirical core degree proportions converge to
\[
 \rho_d=\frac{\lambda^d}{d!(e^\lambda-1-\lambda)}\quad(d\ge2),
 \qquad D=\sum_{d\ge2}d\rho_d=\frac{\lambda}{1-a}.
\]
The empirical means converge to $D$ as well, so by subtracting the contribution of degrees at most a fixed cutoff from $L/v$, convergence holds for expectations of any fixed function of degree with at most linear growth. All statements are for the endpoint model prior to conditioning on simplicity.

\emph{Core bound.}
We show that, with probability tending to one on simple realizations, $\alpha(H)<0.484v$. Write $x=j/L$, $w=k/L$. Uniform Stirling bounds in~\eqref{eq:priority-pairing} give
\[
 \log\frac{k!(j-k)!(L-2j-1)!!}{(L-1)!!}
 =L\phi(x,w)+O(\log(2L)),
\]
where
\[
 \phi(x,w)=w\log w+(x-w)\log(x-w)+(1/2-x)\log(1-2x).
\]
We use $0\log0=0$ and $(-1)!!=1$, including all boundary cases of $0\le w\le x\le1/2$. For $s\ge0.484v$, the limiting logarithmic upper bound per core vertex is
\begin{equation}\label{eq:priority-entropy}
 F(x,w)=D\bigl(\phi(x,w)-x\log(uy)-w\log(tb)\bigr)
 -0.484\log z+\sum_{d\ge2}\rho_d\log P_d.
\end{equation}
Here the parameter $b$ in $P_d$ is the positive marking variable of Lemma~\ref{lem:random-priority-bound}, not the leaf-removal root. For any fixed admissible tuple, $\log P_d=O(d+1)$ (the inside term is at least $zu^d$ and the terms admit the exponential upper bound below), so the empirical convergence established above applies.

We give an exact finite verification that for each point in the closed triangle $0\le w\le x\le1/2$ an admissible rational tuple makes~\eqref{eq:priority-entropy} less than $-0.001$. For a fixed tuple $F$ is convex on this triangle: the terms involving $x,w$ are linear combinations of convex functions of nonnegative affine arguments and linear functions, with the three entropy terms having positive coefficients. Therefore its upper bound on any subtriangle is the maximum of its vertex bounds. Subdivide the initial triangle with vertices $(0,0),(1/2,0),(1/2,1/2)$ by joining edge midpoints; recurse on subtriangles. The supplementary certificate \texttt{anc/random/core\_priority\_4\_certificate.json} gives 58 terminal subtriangles and five positive rational parameters per subtriangle, with $z\ge1$. Its keys specify the successive choices of child triangle: for vertices $A,B,C$ and edge midpoints $AB,AC,BC$, the children in order are $(A,AB,AC)$, $(AB,B,BC)$, $(AC,BC,C)$, $(AB,BC,AC)$. Thus checking that the keys form a complete subdivision proves coverage, rather than merely testing sample points.

The accompanying verifier \texttt{anc/random/verify\_core\_priority\_4.py} uses rational arithmetic with outward rounding at scale $10^{-15}$. It brackets $a$ between $0.11188309148$ and $0.11188309150$ by testing the fixed-point equation at the endpoints and using the derivative bound $16\exp(-4e^{-0.11188309150})<1$ on the interval from zero to the upper endpoint. It then bounds the quantities in~\eqref{eq:priority-core-limits}; in particular
\begin{equation}\label{eq:priority-slack}
 h>0.76,\qquad \frac{h-i}{2h}-0.484>0.0015.
\end{equation}
For~\eqref{eq:priority-entropy} sum through $d=32$. With $A=\max(1,u(1+t),1+y)$ and $B=z+\max(1,b)$, we have $P_d\le BA^d$, and the omitted sum is bounded above by
\[
 \rho_{33}\left(\frac{\log B}{1-r}
 +\log A\left(\frac{33}{1-r}+\frac r{(1-r)^2}\right)\right),
 \qquad r=\lambda/34.
\]
Indeed, $A_d(t)\le(1+t)^d$ and $B_d(y,b)\le\max(1,b)(1+y)^d$; the successive tail mass ratio is at most $r$. To enclose exponentials with nonnegative argument at most five use the degree-sixty Taylor sum and the geometric tail bound; for negative arguments use reciprocals. For logarithms reduce a positive rational by powers of two to $[1,2]$, and use the first eighteen terms of $2\sum_{j\ge0}q^{2j+1}/(2j+1)$, $q=(x-1)/(x+1)$, with remainder at most $2q^{37}/(37(1-q^2))$. The verifier checks 174 vertex bounds, all strictly below $-0.001$; the largest certified upper bound is less than $-0.00156$. These are interval bounds, not numerical optimization assumptions.

Since the parameter table is finite, with probability tending to one the empirical core means and all the degree averages used in~\eqref{eq:priority-entropy} are simultaneously within a sufficiently small fixed tolerance of their limits, and $v$ is linear in $N$. On those degree profiles the conditional bound in~\eqref{eq:priority-pairing} is exponentially small for every admissible $(s,j,k)$ with $s\ge0.484v$, uniformly by the certificate. There are only $O(N^3)$ triples because $L=O(N)$. Markov's inequality and Lemma~\ref{lem:random-priority-bound} imply that a simple core with independence number at least $0.484v$ has probability $o(1)$ in the endpoint model. In particular the probability that the initial graph is simple and has such a core is $o(1)$. Conditioning on simplicity, an event with probability bounded below by a positive constant, transfers both this assertion and~\eqref{eq:priority-core-limits} to the uniform simple graph with $2N$ edges.

\emph{Transfer and exponential bound.}
Equation~\eqref{eq:core-independence} and~\eqref{eq:priority-slack} now give
\[
 \alpha(G)\le \left(\frac12-h\left(\frac{h-i}{2h}-0.484\right)+o(1)\right)N
 \le 0.499N
\]
with probability tending to one in the uniform simple graph with $2N$ edges. Couple this graph with $G(N,4/N)$ by using a common uniform ordering of the possible edges and a binomial edge count for the latter. The count differs from $2N$ by $o(N)$ in probability, and each edge addition or deletion changes the independence number by at most one. Thus $\alpha(G(N,4/N))\le0.4995N$ with probability tending to one, and its expectation is at most $(0.4995+o(1))N$. Expose the independent groups of Bernoulli edge indicators consisting, for each vertex in a fixed order, of its edges to later vertices. Changing one group changes the independence number by at most one, because the two graphs agree after deleting that vertex. The bounded-differences inequality gives an exponential upper tail at $N/2$. Monotonicity under adding edges extends it to all $c\ge4$. The even-label independent set obstruction and the probability of the edgeless graph give the two uniform-primality conclusions as in Theorem~\ref{thm:random-degree-exclusion}.
\end{proof}

\subsection{Private-neighbor exchanges and exclusion below mean degree four}

A maximum independent set obeys more than the one-vertex exchange condition. A two-edge configuration involving private neighbors permits a simultaneous exchange, except on short cycles. This leads to a stronger pairing estimate.

\begin{lemma}[Private-neighbor exchange obstruction]\label{lem:random-private-exchange}
Let $S$ be a maximum independent set in a simple graph. An outside vertex is \emph{private} if it has exactly one neighbor in $S$, and a vertex of $S$ is marked if it has a private neighbor. Then:
\begin{enumerate}
\item A vertex of $S$ outside all triangles has at most one private neighbor.
\item An outside vertex with at least two neighbors in $S$ which lies on neither a triangle nor a five-cycle has an unmarked neighbor in $S$.
\end{enumerate}
\end{lemma}
\begin{proof}
Two private neighbors of the same selected vertex must be adjacent, since otherwise replacing that vertex by the two neighbors increases $|S|$. Thus the selected vertex lies on a triangle. For the second assertion, suppose that an outside vertex $w$ has $\ell\ge2$ neighbors in $S$, all marked. Choose one private witness for each of these $\ell$ neighbors. The witnesses are distinct and have no neighbors in the remaining part of $S$. A witness adjacent to $w$ gives a triangle through $w$ and its selected neighbor; two adjacent witnesses give a five-cycle through $w$ and their two distinct selected neighbors. In the absence of either cycle, $w$ and all $\ell$ witnesses are independent and can replace the $\ell$ neighbors of $w$ in $S$, a contradiction.
\end{proof}

\begin{lemma}[Priority-weighted three-class pairing bound]\label{lem:random-private-pairing}
Let $d_1,\ldots,d_v\ge2$ have even sum $L$, and give the vertices independent continuous uniform priorities, independently of a uniform pairing of their half-edges. Fix an exceptional vertex set $E$. Consider independent dominating sets $S$ with size $s$ and degree sum $j$, having $k$ private outside vertices and $\ell$ nondistinguished half-edges at the marked vertices of $S$. Here a private outside vertex is one with exactly one half-edge going into $S$, and distinguished half-edges in $S$ are those paired to the private vertices. Require all private vertices to have higher priority than their selected neighbor, that a marked vertex outside $E$ have exactly one private neighbor, and that every outside vertex not in $E$ with at least two half-edges paired into $S$ have at least one of them paired to an unmarked vertex. For $z\ge1$ and $u,y,t,b,r,q>0$ define
\begin{align*}
 P_d={}&zu^d(1+\tfrac d2 tr^{d-1})+dyb
       +\sum_{a=2}^d\binom da y^a\sum_{m=0}^{a-1}\binom am q^m,\\
 P_d^*={}&zu^d\left(1+\sum_{a=1}^d\binom da\frac{t^ar^{d-a}}{a+1}\right)
       +dyb+\sum_{a=2}^d\binom da y^a(1+q)^a .
\end{align*}
If $Z_{s,j,k,\ell,E}$ counts the sets with these restrictions, then
\begin{equation}\label{eq:random-private-pairing}
 \mathbb E Z_{s,j,k,\ell,E}\le
 \frac{k!\ell!(j-k-\ell)!(L-2j-1)!!}{(L-1)!!}
 \frac{\prod_{i\notin E}P_{d_i}\prod_{i\in E}P_{d_i}^*}
 {z^s(uy)^j(tb)^k(rq)^\ell}
\end{equation}
for $k,\ell\ge0$, $k+\ell\le j\le L/2$.
\end{lemma}
\begin{proof}
Partition the selected half-edges into three classes: distinguished, nondistinguished at marked vertices, and those at unmarked vertices. Their sizes are $k,\ell,j-k-\ell$. For each selected vertex with $a$ distinguished half-edges there are $\binom da$ choices, and the probability of satisfying its private-neighbor priority inequalities is $1/(a+1)$; the comparison groups are disjoint. Thus a selected unmarked vertex contributes $zu^d$ and a marked nonexceptional vertex contributes $zu^d dt r^{d-1}/2$. At an exceptional selected vertex all positive values of $a$ are permitted. An outside private vertex contributes $dyb$. For an outside nonprivate vertex choose $a\ge2$ half-edges going into $S$, of which $m$ are to be paired to nondistinguished half-edges of marked vertices. A nonexceptional such vertex requires $m<a$, while at an exceptional vertex $m\le a$. This explains both polynomials and the monomial in the denominator. The coefficients are nonnegative. The three classes pair to their designated outside half-edges in $k!$, $\ell!$ and $(j-k-\ell)!$ ways respectively; the remaining half-edges pair freely. Dividing by the number of all pairings gives~\eqref{eq:random-private-pairing}.
\end{proof}

\begin{theorem}[Exponential exclusion at mean degree $97/25$]\label{thm:random-exchange-exclusion}
There is an absolute $\eta>0$ such that for all $c\ge97/25$ and all sufficiently large $N$ with $c/N\le1$,
\[
 \Pr(\alpha(G(N,c/N))\ge\lceil N/2\rceil)\le e^{-\eta N}.
\]
Consequently $P_{\rm UP}(N,c/N)\le e^{-\eta N}$, and for every fixed $c\ge97/25$ one has $-\log P_{\rm UP}(N,c/N)=\Theta_c(N)$.
\end{theorem}
\begin{proof}
Let $c_0=97/25$. Apply the leaf reduction~\eqref{eq:core-independence} to the endpoint model with $\lfloor c_0N/2\rfloor$ edges. Use the first-phase core distribution and limits of Aronson, Frieze and Pittel as in Theorem~\ref{thm:random-core-exclusion}, now with $c_0>e$ in place of four. Explicitly, let $a$ be the smallest nonnegative root of $x=c_0\exp(-c_0e^{-x})$, $b_0=c_0e^{-a}$, and $\lambda=b_0-a$. Then, in probability,
\[
 \frac vN\to h=\frac{\lambda(1-a)}{c_0},\quad
 \frac LN\to\frac{\lambda^2}{c_0},\quad
 \frac IN\to i=\frac{a+b_0+ab_0}{c_0}-1,\quad
 \frac Lv\to D=\frac{\lambda}{1-a}.
\]
Conditional on the final degree sequence the core is a uniform pairing, and its empirical degree law converges to
$\rho_d=\lambda^d/(d!(e^\lambda-1-\lambda))$, $d\ge2$, including averages of functions growing at most linearly in degree, by the same truncated-Poisson argument as in that theorem.

In the uniform simple graph with $\lfloor c_0N/2\rfloor$ edges, the expected number of triangles and five-cycles is bounded by an absolute constant (count the possible cycles and multiply by the corresponding edge-inclusion probabilities). Hence with probability tending to one there are at most $\lceil\log N\rceil$ such cycles in total. Also the maximum degree is at most $\lceil\log N\rceil$ with probability tending to one: for a specified vertex the upper bound for the probability of degree at least $d$ is $\binom{N-1}d(m/\binom N2)^d$, where $m=\lfloor c_0N/2\rfloor$, and the union bound suffices. The induced core inherits these properties. On such simple graphs, choose a maximum independent set in the core minimizing the sum of the independent priorities. By Lemma~\ref{lem:random-private-exchange} and the one-vertex priority exchange, it satisfies Lemma~\ref{lem:random-private-pairing} with an exceptional set of size at most $5\lceil\log N\rceil$, consisting of the vertices on short cycles in the core.

For any fixed positive tuple, $P_d\ge zu^d$ and $P_d^*\le C^{d+1}$ for some constant $C$ depending on the tuple. On degree sequences with maximum degree at most $\lceil\log N\rceil$, allowing all exceptional sets of size at most $5\lceil\log N\rceil$ in~\eqref{eq:random-private-pairing} therefore costs a factor at most $\exp(O(\log^2 N))$ relative to the bound with $\prod_i P_{d_i}$. In particular this union does not require conditioning the pairing on its short cycles.

Put $s_0=0.4827$, $x=j/L$, $w=k/L$, $\xi=\ell/L$. By Stirling's formula (uniformly up to the boundary, with $0\log0=0$), the limiting exponent per core vertex for $s\ge s_0v$ is bounded by
\begin{align}
 F(x,w,\xi)={}&D(\phi(x,w,\xi)-x\log(uy)-w\log(tb)-\xi\log(rq))\notag\\
 &-s_0\log z+\sum_{d\ge2}\rho_d\log P_d,\label{eq:random-exchange-entropy}\\
 \phi(x,w,\xi)={}&w\log w+\xi\log\xi+(x-w-\xi)\log(x-w-\xi)\notag\\
 &+(1/2-x)\log(1-2x).\notag
\end{align}
Here the error in the pairing-factor logarithm is $O(\log(2L))$ and the exceptional-set cost is $o(N)$. For each fixed tuple, $F$ is convex and continuous on the closed tetrahedron $w,\xi\ge0$, $w+\xi\le x\le1/2$, because each entropy term is a positive multiple of a convex function of an affine argument. The degree function $\log P_d$ has at most linear growth.

We use a finite rational certificate on the entire tetrahedron. Start with vertices $(0,0,0)$, $(1/2,0,0)$, $(1/2,1/2,0)$ and $(1/2,0,1/2)$. At each internal node of a subdivision tree, choose the longest edge (break ties by the lexicographically first pair of vertex indices), and bisect at its midpoint. For edge indices $i<j$, child zero replaces vertex $j$ by the midpoint and child one replaces vertex $i$. The supplementary certificate \texttt{anc/random/core\_exchange\_388\_certificate.json} assigns seven rational parameters $(z,u,y,t,b,r,q)$ to each of 604 terminal tetrahedra. The certificate keys specify the path in this subdivision tree, so checking both children of each internal node gives complete coverage, including all boundary faces.

The verifier \texttt{anc/random/verify\_core\_exchange\_388.py} encloses the smallest root between $0.12748545954$ and $0.12748545956$, testing the signs of the fixed-point equation and bounding its derivative by $c_0^2\exp(-c_0e^{-0.12748545956})<1$ up to the upper endpoint. It verifies
\begin{equation}\label{eq:random-exchange-slack}
 h>0.739,\qquad \frac{h-i}{2h}-s_0>0.00013.
\end{equation}
For the infinite sum in~\eqref{eq:random-exchange-entropy}, evaluate degrees through 32. With $A=\max(1,u(1+r),1+y(1+q))$ and $B=z(1+t/2)+b+1$, we have $P_d\le BA^d$, by the binomial theorem. With $R=\lambda/34$, the remaining sum is at most
\[
 \rho_{33}\left(\frac{\log B}{1-R}
 +\log A\left(\frac{33}{1-R}+\frac R{(1-R)^2}\right)\right).
\]
The verifier uses the outward rational rounding, exponential and logarithmic remainder bounds described in Theorem~\ref{thm:random-core-exclusion}. It checks $z\ge1$, positivity of the other parameters, complete subdivision coverage and all 2416 vertex evaluations of~\eqref{eq:random-exchange-entropy}, giving strict upper bounds below $-0.0005$. By convexity every point is covered by an appropriate tuple. Thus no numerical optimization assumptions are used in the finite inequality.

The finite tuple table and convergence of the empirical degree law imply that with probability tending to one the limiting bounds hold, with a smaller strict negative margin, on the actual degree profiles. There are $O(N^4)$ possible integer quadruples $(s,j,k,\ell)$ since $v,L=O(N)$. Equation~\eqref{eq:random-private-pairing} and the subexponential exceptional-set factor bound the probability that the initial graph is simple, has the indicated sparse short-cycle and degree properties, and has a core with $\alpha(H)\ge s_0v$ by $o(1)$ in the endpoint model. Conditioning on simplicity (which has probability bounded away from zero) and using the short-cycle and degree estimates for the uniform simple graph proves $\alpha(H)<s_0v$ with probability tending to one there.

Finally~\eqref{eq:core-independence} and~\eqref{eq:random-exchange-slack} give
\[
 \alpha(G)\le\left(\tfrac12-h\left(\frac{h-i}{2h}-s_0\right)+o(1)\right)N
 \le (\tfrac12-0.00009)N
\]
with probability tending to one in the uniform simple graph with $\lfloor c_0N/2\rfloor$ edges. Coupling to $G(N,c_0/N)$ adds or deletes $o(N)$ edges with probability tending to one, so its independence number is at most $(1/2-0.00005)N$ with probability tending to one. As in Theorem~\ref{thm:random-core-exclusion}, the expectation has a fixed linear gap below $N/2$, and bounded differences with the independent groups of edges incident to each earlier endpoint yield an exponential upper tail at $N/2$. Monotonicity in $c$ and the necessary even-label independent set condition give the uniform exclusion. The probability of the edgeless graph gives the reverse exponential-order bound for each fixed $c$.
\end{proof}

\subsection{Arbitrarily deep private-neighbor exchanges}

The preceding three-class estimate corresponds to a single round of a more general structural procedure. We describe the full finite-depth procedure and its associated pairing bound. This gives a way to strengthen the independence obstruction without changing the initial leaf reduction.

\begin{theorem}[Multiround exchange and localization of failures]\label{thm:random-multiround-exchange}
Let $H$ be a finite simple graph and $S$ a maximum independent set, with $T=V(H)\setminus S$. Fix an integer $R\ge1$. In the bipartite graph consisting of edges between $S$ and $T$, perform $R$ parallel rounds as follows. In each round discard the remaining outside vertices having no remaining neighbor in $S$. For every remaining vertex of $S$ having one or more outside neighbors whose only remaining selected neighbor is that vertex, choose one such neighbor as its witness. Remove these selected vertices and their witnesses in matched pairs, and discard the other outside vertices that were private to those selected vertices. After the last round also discard any remaining outside vertex with no remaining selected neighbor.

Write $S_j$ for the selected vertices removed in round $j$ ($1\le j\le R$), $S_{R+1}$ for the remaining selected vertices, and $w_s\in T$ for the witness matched to $s\in S_j$. Then every discarded outside vertex is at graph distance at most $2R$ from a vertex lying on an odd cycle of length at most $4R+1$. In particular, if $H$ has no odd cycle of length at most $4R+1$, no outside vertex is discarded. Moreover:
\begin{enumerate}
\item $w_s$ has exactly one selected neighbor in $\bigcup_{i\ge j} S_i$, namely $s$. For $j\ge2$, it has at least one neighbor in $S_{j-1}$.
\item Every outside vertex which remains after all rounds has at least two neighbors in $S_R\cup S_{R+1}$, and at least one in $S_{R+1}$.
\end{enumerate}
If a maximum independent set minimizing the sum of independent continuous priorities is used, its round-one witnesses all have higher priority than the selected vertices to which they are matched.
\end{theorem}
\begin{proof}
Every discarded outside vertex $w$ has all its selected neighbors among vertices removed by round $R$: this holds for residual degree zero and also for unchosen private vertices because their sole remaining selected neighbor is removed in that round. For a selected vertex $s\in S_j$, the selected neighbors of $w_s$ other than $s$ belong to earlier rounds. Form the closure $A\subseteq S$ of $N_H(w)\cap S$ by recursively adding the selected neighbors of $w_s$ for every $s\in A$. This terminates with marked selected vertices because the nontrivial dependencies strictly decrease the round number. Put
\[
 U=\{w\}\cup\{w_s:s\in A\}.
\]
The witnesses are pairwise distinct, and none is discarded. Consequently $|U|=|A|+1$ and $N_H(U)\cap S=A$. If $U$ were independent, replacing $A$ in $S$ by $U$ would give a larger independent set. Thus two vertices of $U$ are adjacent. In the crossing bipartite graph every vertex in $U$ is joined to $w$ by a walk of length at most $2R$: on a dependency chain, each selected vertex and its witness cost two edges from the preceding outside vertex, and round numbers strictly decrease. The two adjacent outside vertices are therefore joined in the crossing graph by an even walk of length at most $4R$, hence by a simple even path of no greater length. Their outside edge closes an odd cycle of length at most $4R+1$. Its endpoint is within distance $2R$ of $w$. This proves localization, including the case when the closure is empty (which would make $w$ itself an augmenting isolated outside vertex).

The first neighborhood property follows from how a witness is chosen. A witness in round $j\ge2$ was present but neither private nor of residual degree zero at the start of round $j-1$; therefore its residual degree fell from at least two to one by deleting at least one selected neighbor in round $j-1$. Similarly every final remaining outside vertex had at least two selected neighbors available at the beginning of round $R$, and at least one after the last zero-degree discard. Finally a round-one witness is private in the original crossing graph, so replacing its sole selected neighbor by it gives an independent set of the same size. Minimality of the sum of priorities forces the stated comparison almost surely.
\end{proof}

\begin{corollary}[Logarithmic-depth exchange in sparse random graphs]\label{cor:random-multiround-depth}
Fix $c>1$ and $0<\epsilon<1$. With probability tending to one in $G(N,c/N)$, simultaneously for every induced subgraph and every maximum independent set in that subgraph, the procedure of Theorem~\ref{thm:random-multiround-exchange} with
\[
 R=\left\lfloor\frac{(1-\epsilon)\log N}{6\log c}\right\rfloor
\]
(for sufficiently large $N$) discards at most $N^{1-\epsilon/2}$ outside vertices. The conclusion holds for every choice of witnesses. In particular it applies to the leaf-reduced core whenever that core is nonempty.
\end{corollary}
\begin{proof}
Let $B$ be all vertices at distance at most $2R$ from an odd cycle of length at most $4R+1$ in the original graph. Each vertex of $B$ is certified by a simple cycle of length $3\le l\le4R+1$ and a simple path of length $0\le t\le2R$ meeting that cycle only at its first vertex. Count ordered descriptions starting with the attachment vertex of the cycle and following the path; every certificate uses $l+t$ distinct vertices and $l+t$ distinct edges. Hence, even allowing even cycle lengths,
\[
 \mathbb E |B|\le
 \sum_{l=3}^{4R+1}\sum_{t=0}^{2R}c^{l+t}
 =O_c(c^{6R+1})=O_c(N^{1-\epsilon}).
\]
Markov's inequality gives the claimed size bound with probability $1-O_c(N^{-\epsilon/2})$. A discarded vertex in any induced subgraph has a certificate in that subgraph by Theorem~\ref{thm:random-multiround-exchange}, which is also a certificate in the original graph. Thus all choices and all subgraphs have their discarded vertices contained in the same $B$.
\end{proof}

\begin{lemma}[Multiround pairing bound]\label{lem:random-multiround-pairing}
Fix $R\ge1$ and degrees $d_1,\ldots,d_v\ge2$ of even sum $L$. Pair the half-edges uniformly and assign independent continuous uniform priorities. Use classes $D_j,M_j$ ($1\le j\le R$) and $M_{R+1}$ for the selected half-edges: $D_j$ consists of the unique distinguished edge to the witness from each round-$j$ selected vertex, $M_j$ consists of the other half-edges at round-$j$ selected vertices, and $M_{R+1}$ consists of those at unremoved selected vertices. Let $k_j$ be the number of half-edges in $D_j$ and $l_j$ the number in $M_j$. Put $J=\sum_{j=1}^R k_j+\sum_{j=1}^{R+1}l_j\le L/2$.

For positive parameters $a_j,A_j$ ($1\le j\le R$), $b_j,B_j$ ($1\le j\le R+1$), and $z\ge1$, define $\gamma_1=1/2$, $\gamma_j=1$ for $j\ge2$, and
\begin{align*}
 C_d&=z\left(b_{R+1}^{d}+\sum_{j=1}^R\gamma_j d a_j b_j^{d-1}\right),\\
 W_{1,d}&=d A_1,\\
 W_{j,d}&=d A_j\left[
 \left(1+\sum_{i<j} B_i\right)^{d-1}
 -\left(1+\sum_{i<j-1}B_i\right)^{d-1}\right]\quad(2\le j\le R),\\
 U_d&=\left(1+\sum_{i\le R+1}B_i\right)^d
       -\left(1+\sum_{i\le R}B_i\right)^d
       -dB_{R+1}\left(1+\sum_{i<R}B_i\right)^{d-1},\\
 P_d&=C_d+\sum_{j=1}^R W_{j,d}+U_d,\\
 P_d^*&=P_d+\left(1+\sum_{i=1}^{R+1}B_i\right)^d.
\end{align*}
Here the differences of expressions are polynomials with nonnegative coefficients. For a fixed exceptional set $E$, let $Z$ count classified independent sets of size $s$ and the indicated half-edge counts, with distinct marked--witness pairs, permitting discarded outside vertices only in $E$, satisfying the half-edge analogues of the two neighborhood properties of Theorem~\ref{thm:random-multiround-exchange}, and imposing the priority comparison at round one. Then
\begin{equation}\label{eq:random-multiround-pairing}
 \mathbb E Z\le
 \frac{\prod_{j=1}^R k_j!\prod_{j=1}^{R+1}l_j!\,(L-2J-1)!!}{(L-1)!!}
 \frac{\prod_{i\notin E}P_{d_i}\prod_{i\in E}P_{d_i}^*}
 {z^s\prod_{j=1}^R(a_j A_j)^{k_j}
       \prod_{j=1}^{R+1}(b_j B_j)^{l_j}} .
\end{equation}
In addition every such classification satisfies
\[
 l_j\ge k_j\ (1\le j\le R),\qquad
 l_{j-1}\ge k_j\ (2\le j\le R),\qquad
 s\le\sum_{j=1}^R k_j+l_{R+1}/2.
\]
\end{lemma}
\begin{proof}
At a round-$j$ selected vertex choose one of its $d$ half-edges to distinguish, giving $d a_j b_j^{d-1}$. Round-one comparisons have probability $1/2$ each, independently because these marked--witness pairs are vertex-disjoint; no priority comparisons are imposed at later rounds. An unremoved selected vertex has weight $b_{R+1}^d$. The factor $z$ counts selected vertices.

At a round-one witness there is exactly one selected half-edge partner, of class $D_1$. At a round-$j$ witness for $j\ge2$, one half-edge is paired into $D_j$, and the others either have outside partners or partners of classes $M_i$, $i<j$; at least one has class $M_{j-1}$. This yields the two witness polynomials. A final remaining outside vertex has at least one partner of class $M_{R+1}$ and at least two total partners of classes $M_R,M_{R+1}$. The polynomial $U_d$ counts these options by first excluding zero partners from $M_{R+1}$ and then excluding exactly one from there and none from $M_R$. No distinguished class is available to outside vertices other than its own round's witnesses. Discarded outside vertices have only ordinary selected partners or outside partners, counted by the additional polynomial in $P_d^*$. These interpretations also verify nonnegative coefficients.

Expand the product of the vertex polynomials. Its coefficient corresponding to selected size $s$ and equal inside/outside counts for each class counts choices of all half-edge classes with the priority probability included. Match the $k_j$ distinguished and $l_j$ ordinary half-edges bijectively to the designated outside half-edges of each class; the remaining $L-2J$ half-edges pair arbitrarily. This proves the factorial factor, and evaluation at positive parameters bounds the coefficient by the displayed monomial quotient. The argument counts classified sets, so allowing multiple classifications only increases the bound.

Each marked selected vertex has degree at least two, giving at least one ordinary half-edge in addition to its distinguished one. Each later witness uses at least one ordinary half-edge of the preceding round, and these half-edges are distinct across witnesses. Finally each remaining selected vertex has at least two ordinary half-edges of the last class. These three facts give the three inequalities.
\end{proof}

\begin{theorem}[Finite-depth variational exclusion criterion]\label{thm:random-multiround-exclusion}
Fix $c>e$. Let $a$ be the smallest nonnegative solution of $a=c\exp(-ce^{-a})$, $b=ce^{-a}$, $\lambda=b-a$, and set
\[
 h=\lambda(1-a)/c,\quad i=(a+b+ab)/c-1,\quad
 D=\lambda/(1-a),\qquad \rho_d=\frac{\lambda^d}{d!(e^\lambda-1-\lambda)}\quad(d\ge2).
\]
For a fixed depth $R\ge1$ and $0<s_0<(h-i)/(2h)$ define the compact region of nonnegative $x_j$ ($1\le j\le R$) and $y_j$ ($1\le j\le R+1$) by
\[
 q=\sum_j x_j+\sum_j y_j\le1/2,\quad
 y_j\ge x_j\ (j\le R),\quad y_{j-1}\ge x_j\ (2\le j\le R),\quad
 \sum_j x_j+y_{R+1}/2\ge s_0/D.
\]
Write
\[
 \Phi_R(\mathbf x,\mathbf y)=\sum_j x_j\log x_j+\sum_j y_j\log y_j
 +(1/2-q)\log(1-2q),
\]
with its continuous boundary values. Suppose at each point of this region there is a positive parameter tuple of Lemma~\ref{lem:random-multiround-pairing}, with $z\ge1$, for which
\begin{equation}\label{eq:random-multiround-entropy}
 D\left(\Phi_R-\sum_j x_j\log(a_j A_j)-\sum_j y_j\log(b_j B_j)\right)
 -s_0\log z+\sum_{d\ge2}\rho_d\log P_d<0.
\end{equation}
Then there is $\eta>0$ such that $P_{\rm UP}(N,c'/N)\le e^{-\eta N}$ for all $c'\ge c$ with $c'/N\le1$ and sufficiently large $N$. For each fixed $c'\ge c$, the exponential order is exact. For fixed parameters the left side of~\eqref{eq:random-multiround-entropy} is convex in $(\mathbf x,\mathbf y)$; a finite subdivision of the region with strict bounds at every vertex of each simplex is thus a sufficient certificate.
\end{theorem}
\begin{proof}
Use the endpoint model with $\lfloor cN/2\rfloor$ edges and the Karp--Sipser first phase as in Theorem~\ref{thm:random-core-exclusion}, with the general supercritical limits as in Theorem~\ref{thm:random-exchange-exclusion}. The core order $v$, number $L$ of half-edges and number $I$ of removed isolates satisfy $v/N\to h$, $L/v\to D$, $I/N\to i$ in probability. Its conditional degree-sequence model is uniform pairing, with limiting truncated-Poisson proportions $\rho_d$, including empirical averages of functions of at most linear growth. These classical inputs are from~\cite{AronsonFriezePittel1998}; the new step is the multiround exchange estimate on that model.

For fixed $R$, with probability tending to one on simple realizations, the union of distance-$2R$ neighborhoods of odd cycles of length at most $4R+1$ has at most $\lceil\log N\rceil$ vertices. Indeed its expected size is bounded for the uniform simple graph with the given number of edges by the cycle--path count of Corollary~\ref{cor:random-multiround-depth}, using the upper bound $(m/\binom N2)^{l+t}$ for any specified set of $l+t$ edges. The maximum degree is at most $\lceil\log N\rceil$ with probability tending to one by the same union bound as in Theorem~\ref{thm:random-exchange-exclusion}. The core inherits both estimates. A priority-minimizing maximum independent set in the core has a classification as in Lemma~\ref{lem:random-multiround-pairing}, with discarded vertices contained in an exceptional set of at most $\lceil\log N\rceil$ vertices. For each fixed parameter tuple, $P_d\ge zb_{R+1}^{d}$ and $P_d^*\le C^{d+1}$ with a constant $C$ depending only on that tuple and $R$. Summing over all exceptional sets of that size on degree sequences of maximum degree at most $\lceil\log N\rceil$ costs a factor $\exp(O(\log^2 N))$ relative to the product of the $P_d$'s.

If $s\ge s_0v$, the count inequalities of Lemma~\ref{lem:random-multiround-pairing}, with $x_j=k_j/L$ and $y_j=l_j/L$, give the region of the theorem with $D$ replaced by $L/v$ in its final inequality. All accumulation points of such count vectors as $L/v\to D$ therefore lie in the stated region. Uniform Stirling bounds for the factorial factor of~\eqref{eq:random-multiround-pairing}, with fixed $R$, give logarithm $L\Phi_R+O_R(\log(2L))$, including zero counts and $J=L/2$. Since $z\ge1$, use $z^{-s}\le z^{-s_0v}$. The resulting limiting logarithmic bound per core vertex is~\eqref{eq:random-multiround-entropy}. For each parameter tuple $\log P_d=O(d+1)$, so the conditional empirical degree law suffices for its convergence. By compactness and continuity, the strict negativity hypothesis admits finitely many tuples and a uniform negative margin on neighborhoods covering the limiting region; all feasible actual count vectors belong to those neighborhoods when $L/v$ is sufficiently close to $D$. If the region is empty, such counts are already impossible for sufficiently typical $L/v$.

It follows with probability tending to one over typical core degree profiles that~\eqref{eq:random-multiround-pairing} gives an exponentially small upper bound for each count vector and exceptional-set allowance. There are only polynomially many count vectors for fixed $R$. Markov's inequality, the subexponential exceptional-set factor and conditioning on simplicity (of probability bounded away from zero) give $\alpha(H)<s_0v$ with probability tending to one in the uniform simple graph, where $H$ is its leaf-reduced core. The leaf identity~\eqref{eq:core-independence} and the strict inequality on $s_0$ give a fixed linear gap below $N/2$ for the independence number. Coupling the edge count to $G(N,c/N)$ changes it by $o(N)$ with high probability. The same bounded-differences argument as in Theorem~\ref{thm:random-exchange-exclusion} upgrades the linear expectation gap to exponential exclusion, then monotonicity in $c'$ and the even-label independent-set necessity imply the assertion. The edgeless graph gives the matching exponential order for fixed $c'$. Finally all the entropy terms are convex in their nonnegative affine arguments, while the remaining count dependence is linear. This proves the finite vertex-certificate assertion.
\end{proof}

At depth one, $W_{1,d}$ and $U_d$ impose precisely the private-neighbor and unmarked-neighbor restrictions of the earlier three-class argument, with any extra private neighbors assigned to the exceptional outside class. At larger depth, witnesses must have a neighbor removed in the immediately preceding round and no other neighbor among the still-selected vertices. The logarithmic-depth structural result does not by itself justify a logarithmically growing depth in the pairing entropy proof, which is stated for fixed $R$. No improved numerical endpoint is asserted without a verified instance of~\eqref{eq:random-multiround-entropy}.

The established sparse regimes are consequently $0<c\le1.82$ for convergence to one and $c\ge97/25=3.88$ for exponential convergence to zero. The core reduction is classical; the priority-weighted three-class pairing bound uses simultaneous private-neighbor exchanges while allowing the exceptional vertices on short cycles.

\section{Approximate recognition and sparse enumeration}
\label{sec:sparse501}

The factorial cost of listing interval labelings can exceed the entire probability exponent at slowly diverging mean degree. Retaining only divisibility by a fixed set of primes avoids this cost. We first give a deterministic application.

\begin{theorem}[Additive recognition by edge deletions]\label{thm:recognition501}
Let $d(G)$ be the minimum number of edges to delete from an $N$-vertex graph to obtain a uniformly prime spanning subgraph. For every fixed $\eta>0$ one can compute in deterministic polynomial time a number within $\eta N^2$ of $d(G)$. In particular one can distinguish uniformly prime graphs from graphs with $d(G)\ge\delta N^2$ for every fixed $\delta>0$, under this promise.
\end{theorem}
\begin{proof}
Write $I=[1,N]$, $D=H_I(y)$ for a fixed integer $y\ge2$, and $a_0=3/\pi^2$. Uniformly for any interval of this length,
\[
 e(H_I(y))-e(H_I)\le
 \sum_{y<q<N,\ q\ {\rm prime}}\binom{\lceil N/q\rceil}{2}
 \le 2N^2/y .
\]
Indeed a shared divisor divides the difference. By Corollary~\ref{cor:actual-upg-density} a uniformly prime graph with $(a_0+o(1))N^2$ edges embeds into $H_{[1,N]}$, which itself has $(a_0+o(1))N^2$ edges by Theorem~\ref{thm:interval-triangle-free-extremum}. Thus if $L$ is the least number of edges outside a permuted copy of $D$, then
\[
 L\le d(G)\le L+(2/y+o(1))N^2.
\]
For the upper bound intersect with the corresponding copy of the embedded graph. Uniform primality is preserved by edge deletion.

There are $b\le2^{\pi(y)}$ types, the sets of primes at most $y$ dividing a label. Assign these types with their exact multiplicities in $I$. The cost counts edges whose endpoint types intersect. This is exactly the optimization for $L$, since within each type the labels can be assigned arbitrarily.

Here is an explicit approximation algorithm. Partition the vertices into $k$ nearly equal blocks. Process them in order, branching over all possible type counts in the current block consistent with remaining capacities. Also branch over all ordered samples of $s$ vertices with replacement from the union of later blocks, guessing their types. If that union is empty use zero future costs. For each vertex and candidate type, use its exact cost to earlier blocks plus the size of the later union times its average cost to the sample (a nonedge costs zero). Minimize the sum of these scores with the guessed counts by minimum-cost assignment to repeated type slots, ignoring edges inside the block. Retain the least actual cost over completed branches. For $N\ge k$ there are at most $(N+1)^b$ choices of counts and $(Nb)^s$ typed samples per block. Multiplication by $s$ makes each score an integer of size $O(sN)$. Thus for fixed $b,k,s$ the running time is bounded by
\[
 \big[(N+1)^b(Nb)^s\big]^k\,\mathrm{poly}(N).
\]
Even inconsistent sample guesses cause no problem since the final cost is evaluated on an actual assignment respecting all capacities.

To see why a good branch exists, start with an optimal assignment and successively replace one block, leaving later blocks at their original types. Follow the original counts and correctly typed samples. Regardless of tie breaking, keeping those counts allows the unprocessed vertices to retain their original optimal types. For a uniform independent sample each score has expected absolute error at most $N/(2\sqrt{s})$ by the variance bound for a Bernoulli average. Some sample therefore has total absolute error over all vertices of the block and all types at most $b|{\rm block}|N/(2\sqrt{s})$. Comparing the minimizing and original assignments costs at most twice this error plus the number of internal pairs. Summing, the total increase is at most
\[
 bN^2/\sqrt{s}+N^2/(2k),
\]
since each block has size at most $\lceil N/k\rceil$. Writing $A$ for the returned cost, the two bounds relative to $L$ give
\[
 -(2/y+o(1))N^2\le A-d(G)\le
 \bigl(b/\sqrt{s}+1/(2k)\bigr)N^2.
\]
Choose $2/y$, $b/\sqrt{s}$ and $1/(2k)$ each below $\eta/4$. For each fixed tolerance choose a constant cutoff at least $k$ beyond which the transfer error is below $\eta N^2/4$. Below that cutoff, exhaustively test spanning subgraphs by periodic recognition. The polynomial-time existence assertion needs only a finite cutoff for each tolerance. Computing a numerical cutoff by this method would require effective transfer constants. The output estimates distance and need not supply a uniformly prime witness. Taking $\eta<\delta/2$ proves the promise assertion.
\end{proof}

\begin{theorem}[Sparse probability and enumeration]\label{thm:sparse501}
Let $\mathcal C$ be all graphs or the $r$-colorable graphs for fixed $r\ge2$, and set $a=3/\pi^2$ or $a=l_r$, respectively. Let $\mathcal A$ mean uniform primality and membership in $\mathcal C$, without requiring connectivity. If $p=o(1)$ and $Np\to\infty$, then
\[
 \log\Pr(G(N,p)\in\mathcal A)=-(1/2-a+o(1))pN^2.
\]
If $m/N\to\infty$ and $m=o(N^2)$, the number $U_{\mathcal C}(N,m)$ of labeled members with $m$ edges satisfies
\[
 \log\frac{U_{\mathcal C}(N,m)}{\binom{\binom N2}{m}}
 =m\log(2a)+o(m).
\]
More precisely, write $P$ for the probability or the normalized count on the respective left sides before taking logarithms. Set $x=p$ or $x=m/N^2$, respectively, $D=Nx$ and $T=N^2x$. With $\rho_N$ from Theorem~\ref{thm:upg-density-transfer},
\[
 \left|T^{-1}\log P-L_0\right|=O_r\bigl(\rho_N+x+D^{-1/2}\bigr),
 \qquad L_0=\begin{cases}
 a-1/2&\text{independent edges},\\
 \log(2a)&\text{fixed size}.
 \end{cases}
\]
The implied constant is absolute in the unrestricted case. Connectivity adds $O(\log N/D)$ to the error bound. Thus connectivity may also be imposed in the first asymptotic formula if $Np/\log N\to\infty$ and in the second if $m/(N\log N)\to\infty$.
\end{theorem}
\begin{proof}
For each fixed $y$ use all assignments of the preceding types with their prescribed counts, intersecting the resulting hosts with all $r$-color cuts when required. There are at most $(2^{\pi(y)}r)^N$ choices (use factor one in place of $r$ in the unrestricted case). Each has at most $(a+2/y+o(1))N^2$ edges by the truncation estimate and Theorems~\ref{thm:interval-triangle-free-extremum} and~\ref{thm:arithmetic-turan-limit}. Every member lies in one of them. Here the exact multiplicities in $[1,N]$ are essential, since assigning the empty type everywhere would otherwise permit a complete host. Conversely a single connected uniformly prime host in the class has $H=(a+o(1))N^2$ edges by Theorem~\ref{thm:upg-density-transfer} and Corollary~\ref{cor:actual-upg-density}.

Put $M=\binom N2$. A host of size $h$ edges has containment probability $(1-p)^{M-h}$ or $\binom hm/\binom Mm$ in the respective models. For the upper bound one may first enlarge smaller hosts to a common size, the lesser of $M$ and the rounded-up edge bound, by monotonicity. For $h=\Theta(N^2)$ the latter has logarithm $m\log(h/M)+O(m^2/N^2)$ by the product formula. Use the union bound above and the single host below, then let $y\to\infty$ after $N\to\infty$. The logarithmic overhead $O_{y,r}(N)$ disappears on both scales. Requiring a fixed spanning tree in the lower host costs a factor $p^{N-1}$ or $\prod_{j=0}^{N-2}(m-j)/(H-j)$, respectively. The extra logarithmic cost is $O(N\log N)$ under the stated stronger assumptions.

For the quantitative estimate take $y=\lfloor\sqrt D\rfloor$ for large $N$. The normalized logarithmic cost of the union is at most $(\pi(y)\log 2+\log r)/D=O_r(D^{-1/2})$, omitting $\log r$ in the unrestricted case. The actual multiplicities are used, so no estimate for type frequencies with growing $y$ is required. The interval bounds and transfer results above give errors $O_r(\rho_N)$ in the full upper and lower host densities, and truncation adds at most $2/y$. Since $a>0$, the logarithm in the fixed-size expansion has bounded derivative near $2a$. That expansion and $\log(1-p)=-p+O(p^2)$ in their respective models cost $O_r(x+1/N)$ after normalization. Finally the tree factors cost $O(N\log N/T)=O(\log N/D)$, since eventually $p\ge1/N$ or $m\ge2N$ in the respective ranges.
\end{proof}

\begin{theorem}[Onset of the forbidden-subgraph penalty]\label{thm:penalty501}
In the unrestricted case of Theorem~\ref{thm:sparse501}, additionally forbid a fixed simple graph $F$ containing a cycle, as an ordinary subgraph. Put
\[
 d_2=\max_{J\subseteq F,\ v(J)\ge3}\frac{e(J)-1}{v(J)-2},
 \qquad u=N^{-1/d_2}.
\]
In the independent-edge model set $x=p$, $T=pN^2$, and in the fixed-size model set $x=m/N^2$, $T=m$. In the respective sparse ranges, without a connectivity condition, the logarithm of the conditional probability of avoiding $F$ given uniform primality is $o(T)$ if $x=o(u)$, and is at most $-\gamma T$ for some $\gamma=\gamma(F,c)>0$ whenever $x\ge cu$ for a fixed $c>0$. The latter logarithm is $-\Theta_{F,c}(T)$ in the independent-edge model and also at fixed size when $F$ is nonbipartite. We take $\log 0=-\infty$.
\end{theorem}
\begin{proof}
Write $a=3/\pi^2$. Below the scale, choose a maximizing $J$ with $v$ vertices and $e$ edges. Since $d_2>1$, $e>1$ and
\[
 N^v x^e=T(x/u)^{e-1}=o(T).
\]
In the lower host of Theorem~\ref{thm:sparse501} at edge probability $z=O(x)$ the probability of avoiding $J$ is at least $(1-z^e)^{N^v}=\exp(-o(T))$ by positive association of decreasing events. This suffices for $z=p$. For fixed size take $z=2m/H$. The probability of fewer than $m$ edges is at most $\exp(-m/4)$ by the binomial lower tail. Conditional on each size at least $m$, avoidance is at most its probability at size $m$ by uniform subsampling. Indeed if $q_j$ denotes the avoidance probability at size $j$ and $X$ is the binomial edge count, then
\[
 q_m\ge\Pr_z(J\text{ absent})-\Pr_z(X<m)
 \ge \exp(-o(m))-\exp(-m/4).
\]
The second term is negligible relative to the first. Avoiding $J$ excludes $F$, so comparison with the two rates proves the first assertion.

Above the scale we need a uniform supply of copies. First discard isolated vertices of $F$. For $N$ at least the original order every copy extends by arbitrary unused vertices, since copies need not be induced. A maximizing $J$ cannot have isolates, since its ratio exceeds one and deleting isolates increases it. Thus $d_2$ is unchanged. Now put $f=v(F)$ and $b=e(F)$. Already $H_{[1,N]}$ has at least $\kappa_F N^f$ distinct edge sets of copies of $F$ for large $N$. Indeed for a fixed cutoff $w$ the proportion of ordered $f$-tuples having at most one multiple of each prime $q\le w$ tends by the Chinese remainder theorem to
\[
 \prod_{q\le w}\bigl((1-1/q)^f+(f/q)(1-1/q)^{f-1}\bigr).
\]
The infinite product is positive since the losses are $O_f(q^{-2})$. Repeated entries cost $O_f(1/N)$ and larger common primes cost $O_f(1/w)$ by the truncation bound. Fix $w$ large, then divide by at most $f!$. Every permuted truncated host contains a copy of this full host.

For clarity we give the exponential avoidance argument. In such a host at independent edge probability $z\ge c u$, let $\mu$ be the expected number of copies of $F$, and $\Delta$ the sum of joint probabilities over unordered pairs of distinct copies sharing an edge. Then
\[
 \mu\asymp_F N^f z^b,\qquad
 \frac{\mu+\Delta}{\mu^2}
 \le C_F\sum_{J\subseteq F,\ e(J)\ge1}N^{-v(J)}z^{-e(J)}
 \le \frac{C_{F,c}}{N^2z}.
\]
Indeed an overlap with $v(J)$ common vertices and $e(J)$ common edges has $O_F(N^{2f-v(J)})$ placements, and the diagonal uses $J=F$. For every such $J$, $N^{v(J)-2}z^{e(J)-1}$ is bounded below by a positive constant by definition of $d_2$, including the single-edge case.

Independently mark each copy with probability $\theta=\mu/(2(\mu+\Delta))$. Let $A_i$ denote its marked occurrence, in any fixed ordering. Conditional on absence of earlier events, its probability is at least
\[
 \Pr(A_i)-\sum_{j<i,\ j\sim i}\Pr(A_i\cap A_j),
\]
where $\sim$ means sharing an edge. Indeed first condition on absence of earlier nonneighbors, independent of $A_i$. Under this decreasing condition each increasing intersection has probability at most its unconditional value. Subtract the neighboring intersections and divide by the conditional probability of avoiding the earlier neighbors, at most one. The association facts used here follow by induction on independent bits, conditioning on the last bit and using that two monotone functions in the same direction have nonnegative covariance on one bit. The conditioning probabilities are positive since all marks can be absent. A negative lower bound is automatic, and otherwise dividing by a probability at most one preserves the bound. Each unordered neighboring pair is subtracted once, at its later event. Multiplying the avoidance bounds gives
\[
 \Pr(F\text{ absent})\le\exp(-\theta\mu+\theta^2\Delta)
 \le\exp\bigl(-\mu^2/(4(\mu+\Delta))\bigr)
 \le\exp(-\gamma_{F,c}N^2z).
\]
In the fixed-size model on a host with $h$ edges use $z=m/h\ge x$. Conditioning on exactly $m$ edges costs at most $h+1$ since $m$ is a binomial mode.

The resulting penalty is uniform in $y$. For fixed $y$ the truncation contribution to the normalized upper exponent is at most $2/y+o(1)$ for independent edges and $\log(1+2/(ay))+o(1)\le 2/(ay)+o(1)$ at fixed size. In the upper union bound of Theorem~\ref{thm:sparse501} fix $y$ so large that the truncation loss in the logarithm is less than half this penalty, then absorb the $O_y(N)$ overhead. Dividing by the unrestricted probability gives the asserted exponential upper bound. For the independent-edge model the edgeless graph gives a matching lower bound of order $\exp(-O(T))$. In the fixed-size model for nonbipartite $F$ the same lower bound follows from the bipartite case of Theorem~\ref{thm:sparse501}. For bipartite $F$ avoidance can be impossible at prescribed size.
\end{proof}

For $F=K_s$, $s\ge3$, each subgraph on $j\ge3$ vertices has ratio at most $(j+1)/2$, attained by the clique. Thus the onset is $N^{-2/(s+1)}$, in particular $N^{-1/2}$ for triangles. This describes a change in exponential cost, not the first appearance of a copy. The proofs are independent of computation. The program \texttt{anc/sparse501/check.py} checks truncation, exact finite assignment optima and avoidance inequalities. The independent program \texttt{anc/sparse502/independent.py} also tests the proof branch that follows optimal block counts and correctly typed samples, as well as additional forbidden graphs. These branch tests use a known optimum to check the argument and do not implement the entire approximation algorithm.

\chapter{Conclusion}\label{nav:chap:questions}

\section{Synthesis of the results}\label{nav:sec:conclusion}

Uniform primality links structural graph theory to the arithmetic of consecutive integers. In contrast to prime labeling on a single interval, it requires one fixed graph to admit a coprime labeling on every translate, while permitting the labeling itself to vary. The finite periodicity criterion of Theorem~\ref{uni:thm:period} makes this universal requirement exact. The independence obstruction, prime coverings and canonical interval graphs place restrictions on possible structures; uniform sieve estimates, prime separation and local arithmetic backbones provide complementary means of construction. The results of the preceding chapters illustrate how these restrictions and constructions interact.

\subsection{Trees, cycles and path insertions}
 The high-degree spiders of Theorem~\ref{thm:near-star-short-spiders} have just two leg lengths, degree $N-O_\varepsilon(N^{1/2+\varepsilon})$, diameter $O_\varepsilon(\log\log N)$ and template complexity between linear and quasipolynomial. The skeleton has only one branching vertex, in contrast to the earlier near-star backbone.
The finite tree census through order twenty-five identifies the first nonstar exceptions and proves nonmonotonicity of the sufficient diameter threshold (Theorems~\ref{thm:first-nonstar}, \ref{thm:diameter-nonmonotone}, \ref{thm:census25}). Every tree with at most four leaves is uniformly prime, and the length-two spider classification gives the exact transition from uniform primality to nonuniform primality (Corollary~\ref{cor:four-leaf-complete} and Theorem~\ref{tree:thm:classification}). Every perfect binary tree admits a construction using at most two parity templates (Theorem~\ref{thm:perfect-binary}); the full binary tree result through order forty-one has a separate finite certificate (Theorem~\ref{thm:full-binary-fortyone}). A general residue-domain recursion yields a $p$-template bound for rooted binary trees with a designated child of prime-power-minus-one order at each binary vertex, and a four-template bound for mixed dyadic and prime-power spine trees under a residue-omission condition; the latter is sharp in a family with unbounded branch count (Theorem~\ref{thm:residue-domain-binary}, Corollary~\ref{cor:prime-child-order}, Theorem~\ref{thm:mixed-prime-spine-four} and Corollary~\ref{cor:mixed-prime-spine-exact-four}). The recursive mixed-prime continuation-path theorem extends the boundary construction to arbitrarily nested side subtrees, allowing compatible transitions between distinct prime-power block orders and giving at most six templates on the two-prime class; all roots can be tested in linear time for fixed prime set (Theorem~\ref{thm:recursive-mixed-prime}, Corollaries~\ref{cor:recursive-six} and~\ref{cor:recursive-mixed-unrooted}).

\paragraph{Long legs.} The long-leg reservoir extends to arbitrary numbers of rooted uniformly prime pieces of maximum order $s$, with the sufficient length condition $t^{3/2}\ge Cn(s+\log^2 n)\log^2 n$ and the stated root-parity hypothesis (Theorem~\ref{thm:rooted-module-reservoir}). This gives a sublinear diameter regime even for some trees with unbounded branching (Corollary~\ref{cor:rooted-module-diameter}).

\paragraph{Cycle insertions.} For unicyclic graphs, the independence criterion is sufficient and necessary for all common-root and fork forms, with no size restriction, and for every two-leaf unicyclic graph above the explicit global order cutoff (Corollary~\ref{cor:all-common-and-stem} and Theorem~\ref{thm:explicit-global-two-leaf}). For distinct roots at distance at most four on odd cycles, prime-power-offset scaffolds give uniform primality with opposite-parity arms and with two odd arms when one arm has length one; for adjacent roots and sufficiently large cycle length in those families all admissible arm lengths work (Theorem~\ref{thm:distinct-root-scaffolds}). The general two-ended insertion theorem now has a linear sufficient bound $t\ge(7+\varepsilon)M$ for sufficiently large $t$, with the same parity and first-label access hypotheses. It gives an arithmetic-unrestricted linear long-arc classification and a linear sufficient even subdivision bound (Theorem~\ref{thm:linear-two-ended-insertion}, Corollary~\ref{cor:linear-long-arcs}). For bipartite cores of bounded degeneracy, a fixed number of selected paths of length linear in the core order always suffices, independently of maximum degree, parity, and length ratios (Theorem~\ref{thm:linear-degenerate-bipartite-paths}). For a core of order $M$ with a leaf and maximum degree at most $\Delta$, Theorem~\ref{thm:general-simultaneous-subdivisions} gives the criterion $\mathcal A(G)$ after lengthening $q$ reserved chains of length at least $4\Delta+7$ by at least $C_{q,\Delta}(M+2)\log(M+2)$ vertices each, independently of parity and relative size. The eventual bounded-leaf and bounded-cycle theorems extend the scope of this structural approach (Theorem~\ref{thm:bounded-leaf-global} and Corollary~\ref{cor:bounded-cactus-global}).

The triangular expansions provide exact criteria in a class with a growing number of cycles. For a nontrivial base tree with at most five leaves, replacing each edge by a triangle retaining that edge, and attaching one positive-length plain path at any original vertex, yields a uniformly prime graph exactly when the plain path has odd length (Theorems~\ref{thm:four-leaf-triangular-all-roots} and~\ref{thm:five-leaf-triangular-all-roots}). The finite-state composition theorem treats arbitrary numbers of branches when the off-spine rooted decorations have at most four edges (Theorem~\ref{thm:spine-four-edge-all-roots}). These exact results combine local residue certificates with arithmetic extensions valid over unrestricted structural lengths.

\section{Induced hosts and attachments}
 The single-leaf theorem realizes every prescribed induced subgraph in a $2$-connected core of a uniformly prime host at every sufficiently large even order (Theorem~\ref{thm:one-leaf-induced}). One bridge is optimal by the minimum-degree obstruction. Overlapping cycle blocks and movable interior labels give host degree at most $\max\{4,\Delta+2\}$, with linear order at fixed bandwidth and degree.

\paragraph{Degree constraints.} Any bounded-degree connected core with one spare degree admits linear-order connected uniformly prime induced hosts of every sufficiently large order, formed by a single tree attached at a prescribed spare vertex, even in the nonbipartite class. The exact asymptotic maximum-degree budget for connected hosts is therefore $\max\{2,\Delta+\mathbf1_{\rm regular}\}$ (Theorem~\ref{thm:degree-preserving-general}, Corollary~\ref{cor:degree-host-exact}). For disconnected cores the same budget formula holds with regularity replaced by the presence of a regular component of degree $\Delta$ (Corollary~\ref{cor:disconnected-degree-budget}).

\paragraph{Common hosts.} Common hosts for all targets of order at most $n$ and maximum degree $d\ge3$ require and attain order $\exp((d/2-1)n\log n+O(n))$ at fixed host degree at least $d+1$, or at degree $d$ on excluding $d$-regular components. Both bounds persist in the bipartite setting (Theorem~\ref{thm:degree-bounded-simultaneous}). A fixed set of disregarded primes suffices for relaxed primality uniformly over all graphs of bounded maximum degree. Consequently fixed equal pendant paths produce uniformly prime induced hosts at linear order and preserve all cycles, without a bandwidth restriction (Theorem~\ref{thm:bounded-degree-relaxed-universal}, Corollary~\ref{cor:bounded-degree-constant-corona}). A local bounded pendant-leg condition permits the same degree bound and only a bounded additive increase in diameter (Corollary~\ref{cor:bounded-diameter-degree-preserving}). Bipartite cores of bounded degeneracy have linear simultaneous selected-path thresholds without any maximum-degree bound, and every tree has a linear-order extension obtained by lengthening a specified terminal path while preserving its number of leaves and suppressed tree (Theorem~\ref{thm:linear-degenerate-bipartite-paths}, Corollary~\ref{cor:linear-tree-terminal-homeomorphism}).

\paragraph{Pendant paths.} For a connected core, uniform primality gives $\eta=0$. Otherwise the independence deficit and a local condition on maximum independent sets determine the pendant-path augmentation number (Theorem~\ref{thm:pendant-exact-deficit}). For connected Cartesian products the minimum-degree obstruction is automatic; the marked independence-graph theorem and its applications determine the number of paths for products of paths and cycles, balanced complete multipartite products, and normal Cayley powers (Theorems~\ref{thm:cartesian-marked-independence}, \ref{thm:cartesian-path-cycle-eta}, \ref{thm:cartesian-multipartite-eta}, Corollary~\ref{cor:cartesian-cayley-eta}). In particular $\eta(K_n)=n-2$ for $n\ge3$, and for all sufficiently large $n$ the minimum order with $n-2$ paths at distinct roots is $P(n)=2^{n-2}+2$ (Theorems~\ref{thm:exact-pendant} and~\ref{thm:clique-min-order}). Theorem~\ref{thm:exact-pendant-exponential} also supplies every even order beyond its sufficient bound.

\paragraph{Induced extensions.} In the different problem of unrestricted induced extensions, every finite graph $G$ occurs in a connected uniformly prime host $H$ at every sufficiently large order $N$, with $|E(H)|=N-1+|E(G)|$ (Theorem~\ref{thm:universal-induced}). The transfer from $\rho_{\rm int}(G)$ to $h(G)$ costs a factor of at most $3+o(1)$ for connected cores and $2+o(1)$ for cliques as the injection threshold grows (Theorems~\ref{thm:interval-fixed-transfer} and~\ref{thm:minimax-host-equivalence}). An orbit-sensitive short-gap construction extends the factor-two bound to connected vertex-transitive graphs of independence number at most ten (Corollary~\ref{cor:factor-two-symmetric}). The first obstructed single-gap completion has seven reserved odds and exactly two residue classes modulo $15015$; a three-gap repair resolves both classes (Lemma~\ref{lem:isolated-seven-gap}). The bounded-run-budget lemma handles the additional gap widths up to 22, using separation of obstructed gaps and coprime leaf matchings (Lemma~\ref{lem:ten-alpha-gap-completion}). For cliques the pointwise estimate of Theorem~\ref{thm:point476} strengthens the earlier natural-density conclusion of Corollary~\ref{cor:near-clique-density}. With $M=H_c(n)$ one has
\[
 M\le h(K_n)\le M+O(\sqrt M\log^2(2M)),
 \qquad h(K_n)/H_c(n)\longrightarrow1.
\]
The extension introduces no new cycles.

\paragraph{Sparse cores.} Bounded degeneracy permits linear-order cycle-preserving extensions (Corollary~\ref{cor:degenerate-linear}). The two-scale selection theorem extends this to sparse remainders with exceptional cores of size $O(n/\log^2(2n))$, induced degeneracy $O(\sqrt n/\log(2n))$ and cross-neighbor bound $O(\sqrt n)$, even with two prescribed terminals (Theorem~\ref{thm:two-scale-host}, Corollary~\ref{cor:two-scale-two-terminal}). Simultaneous pruning at all roughness levels and a core-number ordering give the sufficient order $O(Q(G)+(D+1)^2\log^2(D+2))$ (Corollary~\ref{cor:core-profile-host}), allowing linear hosts even for some connected families of unbounded average degree. Prime allocation to independent sets of a fixed template $F$ yields the weighted profile $\mathcal H_F$ with a loss of at most $\exp(O_F(\Lambda(n)))$ for arbitrary blow-ups and sharp order $m(\log(2m))^{1-1/\chi_f(F)}$ for balanced blow-ups of any connected $F$ with an edge (Theorem~\ref{thm:fractional-host}, Corollary~\ref{cor:fractional-balanced-host}). Thus the arithmetic obstruction to dense cores coexists with induced-subgraph universality.

\paragraph{Rooted products.} The common-offset rooted-product theorem gives preservation of uniform primality when all core vertices receive paths of the same even length or of length one less than a power of two (Theorem~\ref{thm:common-path-preservation}). The extensions by five, nine and eleven edges follow by block exchanges (Theorems~\ref{thm:five-path-preservation} and~\ref{thm:nine-eleven-path-preservation}). A general local criterion for remote-prime exchange treats the sole exceptional initial block using single-block certificates and a symbolic pair construction (Theorem~\ref{thm:common-odd-local-criterion}); consequently every common positive length at most thirty-two is covered (Corollary~\ref{cor:common-length-thirtytwo}). A periodic local-state lemma and a change of common root offset from two to four first yield two infinite odd-length progressions. Prime-divisor endpoint repair then completes the universal common-path theorem: adjoining common pendant paths of every positive length preserves uniform primality, without restriction on the core order, structure or degree (Theorem~\ref{thm:common-path-universal}). The shortest failure for unequal attachments on tree cores occurs at augmented order $21$ despite the independence criterion; the exact three- and four-edge central-arm repairs use opposite-parity prime-residue demands. For arbitrary length profiles, bipartiteness characterizes eventual universal preservation (Corollary~\ref{cor:arbitrary-profile-bipartite}, Theorems~\ref{thm:mixed-tree-first-failure} and~\ref{thm:mixed-star-short-repair}).

\paragraph{Terminal constraints.} Marked boundary access and a prime-power bridge criterion extend the common-block method to a single odd exception; thirty verified host embeddings settle this for all cores of finite relaxed complexity through order sixteen (Theorems~\ref{thm:one-exception-factor} and~\ref{thm:odd-exception-sixteen}). Simultaneous central root domains for mixed block orders, combined with the graph-constrained sieve, replace the exponential sufficient order for comparable pendant lengths of either parity by $O_{R,\varepsilon}(n^{2+\varepsilon})$ under the exact independence criterion. Bounded degree gives logarithmic thresholds up to a log--log factor, and suitable degree--bandwidth orderings give constant thresholds (Theorems~\ref{thm:even-path-corona-bandwidth}, \ref{thm:mixed-path-corona-poly}, Corollary~\ref{cor:mixed-path-corona-consequences}). At common even block order $q\ge10$ the affine construction leaves at most $1/Q_q-1/Q_{qn}$ of starting residues uncertified, for every core of finite relaxed complexity; the endpoint-repair theorem supplies the remaining starts for every fixed $q$ (Theorem~\ref{thm:even-path-affine-coverage}). Iterated one-leaf coronas have template complexity bounded independently of the number of iterations (Corollary~\ref{cor:iterated-corona-template}).

\section{Extremal densities and enumeration}
The restricted smooth-difference extremal counts (including the connected construction) have logarithmic expansion $c\log N/\log\log N+c(1+c)\log N/(\log\log N)^2+o(\log N/(\log\log N)^2)$ after normalization by $N$, where $c=\log2$; second-order near-maximizers have prime supports asymptotically equal in cardinality and symmetric difference to the primes below $(\log N)/2$ (Theorem~\ref{thm:smooth-second-order}, Corollary~\ref{cor:sm-second-stability}). Theorem~\ref{thm:prime-exchange495} further shows that every maximizing support product is eventually primorial. These statements concern the restricted families.

\paragraph{Arithmetic coefficients.} The arithmetic Tur\'an deficit as $r\to\infty$ is $e^{-2\gamma}/(2r(\log r)^2)+o(1/(r(\log r)^3))$, also for deterministic sequential prime cuts (Theorem~\ref{cor:sequential-cut-large-r}). The same expansion holds for interval host deficits after normalization by $N^2$ when $r(\log r)^2=o(\log N)$, and transfers to uniformly prime graph deficits under the stronger condition $r(\log r)^3\rho_N=o(1)$ (Corollary~\ref{cor:upg-growing-clique}). For growing $r$ with $\log r=o(\log N)$, both interval losses, for $r$ colors and for exclusion of $K_{r+1}$, are asymptotic to $e^{-2\gamma}N^2/(2r(\log r)^2)$ uniformly over translates (Corollary~\ref{cor:subpoly497}).

\paragraph{Finite approximation.} A color-coupled finite reduction sharpens the approximation brackets for the arithmetic Tur\'an coefficients to width $O(1/(y(\log y)^2))$, uniformly in the clique parameter (Theorem~\ref{thm:color-coupled-turan}). The candidate saturation test at cutoff $23$ fails by an explicit two-type deformation of its finite relaxation (Proposition~\ref{prop:k5-finite-obstruction}); this does not refute the candidate limiting coefficient.

\paragraph{Four colors and five-clique exclusion.} The residual maximum cut and triangle-free extremum on labels prime to six are determined exactly by dominant universal mass and a small integer certificate (Theorem~\ref{thm:residual-turan-exact}); the candidate five-clique-free coefficient follows whenever the first two prime cuts are asymptotically saturated (Corollary~\ref{cor:k5-saturated-prime-cuts}). The full canonical cut is a strict local maximum among arbitrary five-clique-free subgraphs by a fractional transversal and a uniform moment estimate (Theorem~\ref{thm:k5-full-local-saturation}). A separate global charging rule forces every fixed positive excess over the candidate to omit a quadratic number of edges between the last two canonical classes and to contain a positive density of mixed compatible quartets with a missing crossing edge (Theorem~\ref{thm:k5-residual-cross-saturation}); saturation of the last cross cut alone gives the candidate coefficient and edit stability (Corollary~\ref{cor:k5-last-cut-saturation}). The residual optimum is stable globally by an additional weighted clique inequality, yielding a fixed neighborhood defined only by the two initial prime cuts (Theorem~\ref{thm:k5-residual-global-stability}, Corollary~\ref{cor:k5-initial-localization}). The quantitative initial-prime reduction extends the saturated-cut argument to any fixed number of initial prime classes and reduces the parity-saturated five-clique-free problem to the four-clique-free extremum on odd labels (Theorem~\ref{thm:initial-prime-reduction}, Corollary~\ref{cor:k5-parity-reduction}).

\paragraph{Global bounds.} Separate global charging inequalities for edges inside the two residual classes prove the candidate coefficient whenever either source is asymptotically absent, including with unsaturated initial prime cuts, and whenever missing edges are sufficiently concentrated on the parity cut (Theorem~\ref{thm:k5-two-source}, Corollary~\ref{cor:k5-two-source-obstruction}). Joint six-slot charging isolates a mixed compatible-quartet interaction, bounded by its quartet count and by a spectral estimate, and proves the candidate coefficient and edit stability in the sparse mixed-quartet class (Theorems~\ref{thm:k5-joint-charge}--\ref{thm:k5-joint-interaction}, Corollary~\ref{cor:k5-joint-sparse}). A uniform 32nd-moment bound for the source coupling and weighted arithmetic--geometric means extend this global stability to a fixed positive internal-edge allowance on either source, with no assumption on the missing interclass edges (Theorem~\ref{thm:k5-positive-source}). The existing multilevel row relaxation has an explicit fractional obstruction to global localization (Proposition~\ref{prop:k5-multilevel-localization-obstruction}).

\paragraph{Transfer to uniformly prime graphs.} The multiscale transfer from interval coprimality graphs to connected uniformly prime graphs is the link between the interval arithmetic and the exact extremal theory (Theorem~\ref{thm:upg-density-transfer}). It yields the leading edge coefficient $3/\pi^2$ both with and without connectivity; the corresponding bipartite and triangle-free coefficient is $2/\pi^2$, and the $K_4$-free coefficient is $83/(32\pi^2)$ (Corollary~\ref{cor:actual-upg-density}). For triangle supersaturation the sharp onset is $(e^{-\gamma}+o(1))\eta N^3/\log\log(1/\eta)$ in unordered-count normalization above edge count $(2/\pi^2+\eta)N^2$, uniformly over intervals for $1/(\log N\log\log N)=o(\eta)$ and also for connected uniformly prime graphs when $\rho_N=o(\eta)$ (Theorem~\ref{thm:upg-sharp-triangle-supersaturation}). The graphon version has exact constant $3e^{-\gamma}$ in homomorphism-density normalization (Theorem~\ref{thm:upg-triangle-density-onset}). For every integer $r\ge2$ the normalized $K_{r+1}$-free and $r$-colorable maxima differ from $f_r$ and $l_r$, respectively, by $O(\exp(-c(\log\log N)^{1/3}))$ with absolute constants, uniformly in $r$. Spanning-subgraph closure and the canonical interval host convert these results into exact quadratic enumeration rates: if $U(N)$ and $U^{\rm conn}(N)$ count labeled uniformly prime graphs and their connected members, respectively, then
\[
 \lim_{N\to\infty}\frac{\log_2 U(N)}{N^2}
 =\lim_{N\to\infty}\frac{\log_2 U^{\rm conn}(N)}{N^2}
 =\frac{3}{\pi^2}
\]
by Corollary~\ref{cor:upg-enumeration-exact}.

\paragraph{Dense limits.} The exact dense-limit class consists of graphons dominated by the prime-coordinate arithmetic kernel after coupling, including connected approximations of every sufficiently large order. Every fixed motif with an edge uniquely selects the maximal arithmetic kernel, and the log--log stability loss for cliques is sharp (Theorems~\ref{thm:upg-limit-class}, \ref{thm:upg-motif-stability}). The spectral maximum is $RN+o(N)$ with Zagier's coprimality constant $R$, and the sharp spectral deficit is controlled by the edge deficit with a single log--log loss (Theorem~\ref{thm:upg-spectral-stability}, Corollary~\ref{cor:upg-spectral-radius}).
\section{Templates and dyadic embeddings}
 Even connected bipartite uniformly prime graphs of maximum degree three can require stretched-exponential order to embed in an at-most-two-template host, although a finite such host exists. The obstruction applies to any single supporting prime, not only the prime two (Theorem~\ref{thm:expander-one-prime-span}, Corollary~\ref{cor:expander-two-template-gap}).

\paragraph{Chromatic cost.} Template complexity measures arithmetic adaptation across all starts. Allowing any $b-1$ template losses gives sharp chromatic cost $(e^\gamma+o(1))(r+b\log r)$ uniformly in $b$ (Corollary~\ref{cor:sharp-robust-cost}). A fixed-port transfer preserves the chromatic number and girth of smooth-difference cores at the exact minimum chromatic template cost. For each fixed $r\ge3$, edge-resilient reciprocal cliques followed by random thinning and deletion of short cycles give connected uniformly prime $r$-chromatic graphs of bounded degree and girth $\Omega_r(\log\log N)$, at every sufficiently large order and with $\alpha=\lceil N/2\rceil$. Thus large girth incurs no additional template cost. Fixed-girth extremizers also attain the edge lower bound $\Omega_{r,g}(N(\log N)^{\pi(r-1)/(g-2)})$ for $g\ge4$, while the unrestricted sharp connected edge scale has no order divisibility condition (Theorems~\ref{thm:chromatic-fixed-port}, \ref{thm:chromatic-high-girth-minimum}, \ref{thm:chromatic-minimum-edge}, Corollary~\ref{cor:chromatic-girth-edge}).

\paragraph{Induced hosts with few templates.} At bounded degeneracy the sampled injection cover gives $\log\tau(H)=O_D(\sqrt{n/\log(2n)})$ for linear-order induced hosts $H$ of arbitrary connected $n$-vertex cores, by controlling the probability of successful greedy choices uniformly in every translate (Corollary~\ref{cor:sampled-linear-host}). Bounded prime-support size is equivalent to bounded induced-host template budget. With both treewidth and degree bounded, a size-weighted smooth embedding gives $O(n^{1+\varepsilon})$ hosts with constant template complexity; an $S$-unit obstruction excludes a constant budget for $K_{2,m}$ as $m$ grows. The simultaneous linear-order and constant-budget conclusion holds at bounded pathwidth and maximum degree, by the bounded-light-depth span theorem and Wood's tree-partition theorem. For bounded-pathwidth trees the linear-order bound already holds with two parity templates (Corollary~\ref{cor:linear-pathwidth-parity-trees}). At bounded degree, arbitrary trees admit $n^{1+o(1)}$ induced tree hosts with at most four templates and degree increase at most three, using Tijdeman's three-smooth gap estimate. The bounds depend on the structural hypotheses (Theorems~\ref{thm:linear-pathwidth-template-host}, \ref{thm:three-smooth-tree-span}, Corollary~\ref{cor:four-template-near-linear-trees}).

\paragraph{Prime support.} The exact chromatic cost is a total domination number of a prime product, with a reciprocal-clique realization by connected uniformly prime graphs; the relaxed chromatic cost has the same form with the ignored primes deleted. At the minimum chromatic budget every minimum cover uses only mandatory primes. For nonbipartite graphs each two units of budget excess permit at most one additional prime in an economical template, giving sharp edge order $N(\log N)^{\pi(r-1)}$ at the minimum, with connected examples at arbitrarily large orders (Theorems~\ref{thm:chromatic-support-rigidity}, \ref{thm:chromatic-minimum-edge}). The resulting linear chromatic lower bound and exact small-budget chromatic thresholds are given by Theorems~\ref{thm:relaxed-chromatic-domination}, \ref{thm:chromatic-total-domination} and Corollaries~\ref{cor:template-chromatic-frontier}, \ref{cor:chromatic-linear-template}.

\paragraph{Edge counts.} For each fixed template budget, the exact leading coefficient of the extremal edge count is given by a finite residue-size optimization (Theorem~\ref{thm:template-leading-constant}); for three templates the optimizing primes are three and seven, even under connectivity (Corollary~\ref{cor:three-template-leading}). For any fixed template budget $k\ge3$, every sufficiently large edge-extremal graph has a balanced proper two-coloring, even under connectivity; the nonbipartite maximum has the sharp smaller scale $N(\log N)^{\lfloor k/2\rfloor}$, with the same exact leading coefficient under connectivity (Theorems~\ref{thm:template-nonbip-leading}, \ref{thm:template-triangle-bip-leading} and~\ref{thm:connect499}).

\paragraph{Maximum template complexity.} The maximum template complexity is $\exp(N^{1+o(1)})$ even among connected bipartite uniformly prime graphs (Theorem~\ref{thm:template-double-log-density}). The coprimality-refined Dickman envelope bounds the density by $3\rho(1/\delta)/\pi^2$ at double-logarithmic exponent $\delta<1$; the inverse estimate gives $\log\tau(G)\gg N^{e^{-\Delta}}/\log N$ at normalized deficit $0\le\Delta\le1/2$ from the unrestricted extremal density (Corollaries~\ref{cor:template-dickman-envelope}, \ref{cor:inverse-coprime-dickman}). Moreover, unbounded complexity already occurs at maximum degree three within that class, even with girth at least $\log_2 N$ (Theorem~\ref{thm:subcubic-unbounded-graphs}).

\paragraph{Dyadic embeddings.} The dyadic theory distinguishes restricted parity-based realizations from unrestricted uniform primality. The signed-neighborhood and centroid construction yields induced spans at most $n^{D+1}$ for maximum degree $D\ge2$ in trees, and polynomial bounds for graphs assembled from bounded inducedly embeddable pieces along bridges. One connected two-template host of polynomial order suffices simultaneously for every graph of the respective bounded class and order at most $n$ (Theorems~\ref{thm:dyadic-induced-tree-poly}, \ref{thm:dyadic-bridge-pieces-poly}, Corollary~\ref{cor:dyadic-common-tree-host}). The balanced block-product theorem reuses vertex-transitive induced block hosts across nonadjacent regions of the quotient; it yields common two-template hosts of order $\exp(O(D\log(2n)\log(2b)))$ for cacti of maximum degree $D$ and cycle lengths at most $b$, even when cycles share vertices or are odd (Theorem~\ref{thm:dyadic-balanced-block-products}, Corollary~\ref{cor:dyadic-cactus-common-host}). Theorem~\ref{thm:weighted-cactus} removes the cycle-length factor by splitting the two sides of each cycle together, giving a common host of order $n^{O(D)}$ and induced cube dimension $O(D\log n)$ in the bipartite case. The triangle-free dyadic edge extrema have distinct leading coefficients $2/3$ and $1/2$ after normalization by $n\log_2 n$ for ordinary and induced embeddings, respectively; the latter has an exact binary-weight formula, and the ordinary bound has a host-edge stability refinement (Theorems~\ref{thm:dyadic-triangle-free-extrema}, \ref{thm:dyadic-induced-triangle-free-extrema}).

The induced triangle-free dyadic edge extremizer at order $n=2^r$ is uniquely the hypercube; its ordinary dyadic span is its order, but its induced span is exactly $1+\lfloor4n^2/15\rfloor$ (Theorem~\ref{thm:dyadic-cube-rigidity}).

\paragraph{Grids and cylinders.} The unique cut matching gives an exact column-block criterion, and grids and cylinders with a dimension of odd part one, three or five attain the minimum possible dyadic span (Theorems~\ref{thm:dyadic-column-orbits}, \ref{thm:dyadic-grid-oddparts}); every rectangular grid has a parity-template extension with fewer than $5mn/3$ added vertices (Corollary~\ref{cor:grid-mu}). The constrained dyadic-span formula determines parity augmentation for connected graphs of minimum degree at least two, with an optimal even-order host whenever one exists (Theorem~\ref{thm:shortcut-exact}). The exact all-length column-block classification admits only odd parts one, three and five, whereas the two odd-part-seven dimensions have unrestricted dyadic orderings through folding of the explicit $7\times7$ square (Theorems~\ref{thm:dyadic-column-complete}, \ref{thm:dyadic-seven-grids}).

\paragraph{Dyadic recognition.} Dyadic recognition is NP-complete even for planar graphs of maximum degree at most four; both ordinary and induced recognition are fixed-parameter tractable in cycle rank and vertex-cover size (Theorems~\ref{thm:dyadic-np-planar-degree4}, \ref{thm:dyadic-feedback-edge-fpt}, \ref{thm:dyadic-induced-feedback-edge-fpt} and~\ref{thm:dyadic-vertex-cover-fpt}). Private-coordinate detours and three independent ports give induced embeddings for prescribed subdivision lengths at least two when the length-three edge subgraph has maximum average degree at most six, including on all planar base graphs; the twice-subdivided clique of base order $2821$ is an obstruction to unrestricted universality (Theorems~\ref{thm:dyadic-induced-subdivision-lengths} and~\ref{thm:dyadic-length-three-obstruction}). For generalized theta graphs the full induced classification quantifies the tradeoff of length-two and length-three paths at nonadjacent hubs and of length-two and length-four paths at adjacent hubs, with longer paths unrestricted (Theorem~\ref{thm:dyadic-induced-theta-full}). All eight minimal induced theta obstructions are planar, and attaching even cycles along edges gives induced embeddings of all bipartite outerplanar graphs (Corollary~\ref{cor:dyadic-induced-theta-obstructions}). The domination-number theorem gives polynomial ordinary and induced recognition even when both vertex-cover number and cycle rank are unbounded, together with a pathwidth bound in terms of domination number (Theorem~\ref{thm:dyadic-domination-poly}, Corollary~\ref{cor:dyadic-domination-width}).

\section{Recognition and random graphs}
The complexity bounds for general uniform-prime recognition are stated separately in Corollary~\ref{cor:recognition-complexity}. The exact hardness threshold for verifying supplied template covers (polynomial with one supporting prime per template, coNP-complete with two) and for selecting subcovers (NP-complete with one and $\Sigma_2^{\mathsf P}$-complete with two) holds already on paths, by the local reversal realization of finite-domain clauses (Theorems~\ref{thm:path-cover-coNP}, \ref{thm:path-subcover-complexity}). The ETH lower bound in Corollary~\ref{cor:path-cover-eth} complements the subset verification algorithm. These are supplied-family problems and do not settle the hardness of unrestricted uniform-prime recognition.

\paragraph{Conditional structure.} The dense conditioned random-graph theorem and its fixed-size form strengthen the enumeration results to exponential cut-norm concentration around thinned extremal interval hosts. The unrestricted and four-clique-free classes have explicit arithmetic limit kernels, determining every fixed induced subgraph frequency (Theorem~\ref{thm:conditional-dense-structure}, Corollaries~\ref{cor:conditional-fixed-size} and~\ref{cor:conditional-arithmetic-kernels}). Finally, the extremal densities determine the exact fixed-probability exponential rates for $G(N,p)$, whereas sparse random graphs exhibit a threshold scale of $1/N$.

\paragraph{Sparse graphs.} In particular, uniform primality holds with probability tending to one for $G(N,1.82/N)$ by refined kernel-label selection and parity-sensitive staged packing of bounded attached trees in consecutive pairs; uniform primality has probability $\exp(-\Theta_c(N))$ for every fixed $c\ge3.88$, by the leaf-reduced private-neighbor exchange obstruction and the lower bound from the edgeless graph (Corollary~\ref{cor:random-up} and Theorems~\ref{cor:sparse-random-up}, \ref{thm:random-kernel-lower-182}, \ref{thm:random-exchange-exclusion}). The multiround extension localizes failures of maximum-independent-set exchanges near short odd cycles, so a logarithmic number of rounds has only sublinear exceptional vertices in sparse random graphs; for every fixed depth the explicit pairing criterion reduces exclusion to finite-dimensional convex entropy bounds (Theorem~\ref{thm:random-multiround-exchange}, Corollary~\ref{cor:random-multiround-depth}, Theorem~\ref{thm:random-multiround-exclusion}). Theorems~\ref{thm:recognition501}--\ref{thm:penalty501} give a polynomial-time additive approximation to edge-deletion distance, sparse enumeration and probability rates at diverging mean degree, and the scale at which forbidding a fixed cyclic graph incurs an exponential penalty.

For example, if $m/N\to\infty$ and $m=o(N^2)$, the proportion of labeled $m$-edge graphs that are uniformly prime is
\[
 \frac{U_{\rm all}(N,m)}{\binom{\binom N2}{m}}
 =\left(\frac{6}{\pi^2}\right)^m\exp(o(m)),
\]
where $U_{\rm all}$ counts uniformly prime graphs with no additional restriction. The factor $6/\pi^2$ is the limiting fraction of available pairs in an extremal host. Forbidding triangles incurs an additional exponential cost on the scale $m$ once $m$ is at least a fixed positive multiple of $N^{3/2}$. Below that scale the logarithmic penalty is $o(m)$ when $m=o(N^{3/2})$.

The same arithmetic information serves three purposes throughout this study. A shared prime rules out an edge on a given interval. A family of residue assignments can certify a labeling for every translate. At large orders, the frequencies of those residues determine how many edges a host can carry and how many spanning subgraphs it contains. The distinction between a single labeling and a family that covers every start is what connects the structural classifications with the extremal and probabilistic results.

\clearpage
\phantomsection
\addcontentsline{toc}{part}{Appendices}
\appendix

\chapter{Verification of caterpillars and the tree census}\label{nav:app:caterpillars}
The directory \texttt{anc/caterpillars} contains three C++17 verifiers and a Python 3 boundary check. Run all four with assertions enabled. The C++ programs require no data files. The program \texttt{census.cpp} accepts an optional maximum order, defaulting to $17$, and allows parallel processing of tree types with OpenMP.

\section{Center choices and joining differences}
In \texttt{blocks.cpp} precompute smoothness by repeatedly dividing a positive difference $d$ by $\gcd(d,30030)$ until that gcd is one. Accept exactly when the remainder is one. For each length enumerate the increasing offset tuples in the tie order of Lemma~\ref{cat:lem:transitions}. Reject a tuple if a consecutive center difference fails. For each unused offset record the bit mask $M$ of centers at smooth distance. With $c_M$ the counts, require
\[
 \sum_{M\subseteq J}c_M\le14|J|\quad\text{for every proper subset }J.
\]
This test is independent of the starting residue. Store the surviving tuples in order.

For every residue initialize the incoming distance by scanning backwards to the first unit. Process the resulting pairs in a queue, adding a pair only on its first occurrence. For each length and group size take the first stored tuple passing the unit tests and incoming smoothness test. Reject if no tuple works or the resulting distance falls outside $[1,23]$. The queue closes after adding $5934$ pairs to the initial $30030$. This verifies closure for arbitrary successive group sizes.

The program \texttt{boundaries.py} checks the short blocks over the period $30030$, the star obstruction at order seventeen and the pair test of Proposition~\ref{cat:prop:limit24}. Exactly $24$ starting residues modulo $30030$ fail the latter test of smooth center separation and coverage of every unused offset.

\section{Checking the tree census}
The program \texttt{census.cpp} encodes a rooted tree by enclosing the sorted child encodings in parentheses. Equality of encodings is equivalent to rooted isomorphism by induction. Minimizing over roots gives an unrooted code. The counts for orders one through nine are $1,1,1,2,3,6,11,23,47$.

Group equal host adjacency matrices, then use degree refinement to select candidates for isomorphism. In increasing edge count discard a further host only after checking a spanning embedding of a retained host into it. The search budget of $300$ recursive calls per comparison may leave extra hosts. An unsuccessful comparison never discards a host.

For each tree and retained host, try independent vertex sets of the required size for the even labels. Restrict each vertex to offsets of the specified parity and sufficient degree. A placement deletes the offset from the other domains and restricts every unplaced neighbor to adjacent offsets. First try up to $2000$ recursive calls per independent set. If necessary, prescribe the preimage of a minimum-degree host vertex and try up to $5000$ calls for each choice. A failed search leaves the case unverified and prevents acceptance. For every successful map the verifier checks that the images are distinct, in range, and preserve every tree edge. The computation for Theorem~\ref{thm:trees-through-seventeen} verifies $28774611$ such bijections, with no unresolved cases.

\subsection*{Orders eighteen through twenty}
The standalone verifier \texttt{census20.cpp} for Theorem~\ref{thm:first-nonstar} uses C++17 with OpenMP and assertions enabled. It requires no input files. Rooted trees are generated recursively as multisets of rooted branches in a fixed order. For a single centroid take all multisets of total order $n-1$ with each branch of order strictly less than $n/2$. For two centroids join the roots of an unordered pair of rooted trees of order $n/2$. These cases are exhaustive since a centroid has no component larger than half the tree after deletion, and equality identifies the edge joining two centroids. For each vertex the verifier takes subset sums of child subtree sizes together with the size outside its subtree, retaining sums at most $(n-1)/2$.

For each prime $n/2\le p<n$ require that the interval contain two multiples of $p$. Indeed, if there is only one, change the start to zero modulo $p$ while keeping the other prime residues fixed by the Chinese remainder theorem. This can only delete host edges, since previously no pair shared $p$. Apply this independently at each such prime. Reflection identifies starts $a$ and $1-n-a$ modulo $P_n$. After these reductions and merging equal matrices there are respectively $3675$, $10080$ and $19845$ matrices. Merge further only by verified isomorphisms, keeping the actual interval of each representative for the splitting test.

For every pair left by the splitting test, use the parity search above and verify the resulting permutation by taking the gcd of the two actual labels on every tree edge. The run requires the counts in Theorem~\ref{thm:first-nonstar} and zero unresolved pairs. It also checks the three star intervals and the even--odd witnesses of Proposition~\ref{prop:T10-explicit}.

\subsection*{Order twenty-one}
The order-$21$ calculation repeats the centroid enumeration and the same host reductions with the period $9699690$. It retains $67200$ distinct host matrices after reflection, then $49999$ representatives after verified isomorphism tests. The program \texttt{hosts.cpp} in the ancillary directory \texttt{order21} generates these starts. The program \texttt{census.cpp} generates all $2144505$ tree types and skips precisely the star and $T_{10}$. The latter is recognized by a vertex of degree ten with ten neighbors of degree two. These eleven vertices and their ten remaining neighbors exhaust the order, and the tree property forces the remaining neighbors to be distinct leaves.

At maximum degree at most fifteen the splitting lemma applies, and at higher degrees every retained host is checked directly. Exactly $106870190252$ pairs are covered by the lemma and $352815245$ directly checked by verified bijections, with no unresolved cases. The independent audit \texttt{audit.cpp} checks distinctness using canonical codes rooted at the tree centers, and recalculates each splitting mask by deleting a vertex and traversing its components. Both star and spider obstructions are checked by direct gcd calculations. The accompanying instructions reproduce all checks.

\subsection*{Order twenty-two}
The order-$22$ census uses the same period, reflection and prime-residue reductions, followed by verified isomorphisms. The counts of distinct host matrices and retained representatives are $155925$ and $93117$. The program \texttt{hosts.cpp} in the ancillary directory \texttt{order22} generates the representative starts. The rooted multiset enumeration includes the case of two centroids joined by an edge between equally sized rooted trees.

For each representative, the program \texttt{census.cpp} records all globally universal offsets, together with the pairs of offsets that satisfy the two-center coprimality condition of Theorem~\ref{thm:diameter-nonmonotone}. For each tree it computes the component subset sums at each vertex. For each edge whose two sides have size at least two it also computes the subset sums at the two incident vertices when the component on the opposite side of the edge is excluded. These data permit one-center or two-center coverage. For trees of maximum degree greater than fifteen neither criterion is used. All uncovered pairs are checked by gcd-verified spanning bijections, and all successful checks are counted disjointly.

The independent program \texttt{audit.cpp} verifies that the $5623756$ tree types are distinct using canonical codes rooted at the centers. It recalculates both kinds of tree masks by explicit component traversal, and verifies every asserted pair of universally coprime block labels and every global host mask directly by gcd. The tree census has no unresolved case.

\subsection*{Order twenty-three}
The program \texttt{hosts.cpp} in the ancillary directory \texttt{order23} applies the same prime-residue, reflection and isomorphism reductions to the period $9699690$. It produces $277200$ distinct matrices and retains $168809$ representatives, of which $55$ have no globally universal label. The rooted multiset enumeration has $14828074$ types; the star and $T_{11}$ are recognized respectively by degree $22$ and by degree $11$ with eleven degree-two neighbors.

For the three-center criterion in Theorem~\ref{thm:census23}, retain the orders of the three components and their three subset-sum masks. The bit of index $i$ indicates that some subcollection of the branches at the center has total order $i$. For each host, each consecutive subblock has a mask of its universally coprime offsets. For each of the six block orders intersect the shifted subset-sum masks with those universal-offset masks. Check that an admissible middle offset has a coprime neighbor in each of the two other masks. This test is sufficient by the proof of the theorem. The program \texttt{census.cpp} groups trees by their one-center mask and caches identical two- and three-center tests; the component orders and masks are encoded in disjoint bit fields, so that distinct such data cannot share a cache key. Every remaining pair is checked by a spanning bijection with direct gcd verification of all tree edges.

The independent \texttt{audit.cpp} checks distinctness for all $14828074$ codes by rooting at the tree centers. It recomputes all three kinds of component masks by explicit traversal, checks all host universal-block masks by gcd, and verifies the two-center host data. The positive census checks have no unresolved case. The two explicit obstruction intervals are verified by direct gcd computations in \texttt{check\_obstructions.py}. The accompanying programs and instructions reproduce the complete computation.

\subsection*{Complete tree census at order twenty-four}
The host generator \texttt{hosts.cpp} in the ancillary directory \texttt{order24} applies the prime-residue, reflection and isomorphism reductions with period $223092870$. The prime $23$ can occur twice in a block of length $24$ only at its two endpoints; hence the reduced starts are multiples of $23$. After the prime-residue and reflection reductions and merging equal matrices there are $444675$ distinct matrices. Verified isomorphisms retain $305807$ hosts, $104$ of which have no globally universal label.

The program \texttt{census.cpp} in \texttt{order24full} uses the rooted-multiset and centroid enumeration (including both unicentroidal and bicentroidal trees) and excludes the star. It stores the preorder traversal of each tree as a 46-bit balanced-parenthesis word and groups the degree-restricted trees by their one-center masks. The additional degree class is treated by the hub criterion from Theorem~\ref{thm:census24}. The cached two- and three-center criteria use the corresponding component orders and branch subset-sum masks, with the block-size restrictions in that theorem. Every pair not covered by those criteria is checked by a spanning bijection, verifying all tree edges by gcd on the actual consecutive integers. A failed embedding prevents acceptance. The counts are disjoint and exhaust the product of the numbers of nonstar tree types and retained hosts. An optional spanning-subgraph reduction among the $104$ hosts with no global universal label omits none at this order.

The independent audit \texttt{audit.cpp} checks the distinctness of all $39299897$ tree types by rooting at the tree centers and using compact canonical rooted-tree codes. It independently recomputes the three kinds of component masks by explicit traversal and checks all universal-block host masks and the two-center host data by gcd. The program \texttt{shape\_audit.cpp} verifies that each compact preorder code reconstructs the original labeled tree and checks the hub criterion for all $534$ high-degree nonstars. The script \texttt{count\_trees.py} independently computes the rooted- and unrooted-tree census counts via the rooted-tree generating function and tree dissymmetry. The single negative certificate is verified by \texttt{check\_obstruction.py}. The earlier independent radius-two verification in \texttt{order24} is retained as an additional check on the $1243$ diameter-three and diameter-four trees. No tree--host pair remains unresolved.

\subsection*{Complete tree census at order twenty-five}
The period is again $223092870$. The prime $23$ occurs twice in a block of length $25$ precisely when the start is $0$ or $-1$ modulo $23$, and reflection exchanges these residues. The prime-residue and reflection reductions therefore permit enumeration of starts divisible by $23$. The program \texttt{hosts.cpp} in \texttt{order25} produces $1330560$ distinct matrices and retains $886382$ hosts under verified isomorphisms, $244$ with no global universal label. The independent generator \texttt{hosts\_fast.cpp} constructs the matrices directly from prime residue classes and employs an invariant hash only to select candidate isomorphisms; every omission requires an explicitly verified isomorphism. Both generators produce the same representative starts and global universal-offset mask distribution.

The full tree enumeration yields $104636890$ types, with precisely one star, one fully subdivided twelve-leg star, and $1423$ remaining trees of maximum degree at least sixteen. The independent program \texttt{audit.cpp} checks uniqueness of the centered canonical codes, reconstruction from compact preorder words, all three restricted splitting masks by explicit component traversal, the high-degree hub conditions, and all universal-block and two-center host data by gcd. The tree count is also confirmed by the rooted-tree recurrence and tree dissymmetry in \texttt{count\_trees.py}. The negative examples are checked by \texttt{check\_obstructions.py}.

As an independent check, the program \texttt{diam4.cpp} uses the partition enumeration of the diameter-three and diameter-four classes, the restricted splitting criteria and their nonleaf-neighbor relaxation, and direct gcd-verified bijections for every remaining pair. There are no unresolved pairs in these classes. The program \texttt{diam4\_audit.cpp} independently enumerates the diameter partitions in the opposite order, checks canonical-code distinctness, and reconstructs the restricted and relaxed masks by component traversal.

The restricted one-center mask intersection for the low-degree nonexceptional trees consists exactly of offsets $0,1,2$ on the shorter side. This settles $406353$ of the representative hosts. For the remaining $480029$ hosts, the programs \texttt{centroid5.cpp} and \texttt{centroid\_final.cpp} implement the centroid partition and rooted-branch multiset counts of Theorem~\ref{thm:census25}. The first program checks the initial $28882$ of these hosts, in the supplied representative-start order. The second checks the remaining $451147$. Both use connected-center block tests on up to five centers within a branch or including the centroid, with the relaxed offset rules exactly when the centroid has fewer than ten nonleaf neighbors. The second program additionally groups repeated root masks for the cross-centroid tests and uses a core-and-leaf-matching embedding search. The first program verifies its remaining pairs by direct embeddings or by a further connected-center test; the second records any pair not immediately supplied with a bijection.

The independent program \texttt{centroid\_audit.cpp} reconstructs the components by traversal of actual trees, verifies the rooted-branch masks and center rows in both offset modes ($15626$ profiles and $1009204$ four- or five-center rows), and checks the $1380$ centroid partitions and their exact counts. It confirms that $107$ tree types, including the exceptional spider, have a centroid with at least ten nonleaf neighbors. The program \texttt{centroid\_resolve.cpp} supplies actual offset permutations for all $293868$ pairs deferred in the archived run; reuse of a permutation is allowed only after verifying its validity on the new host. The three archived certificate batches contain every deferred pair exactly once. The second search uses a thread-local cache of validated embeddings and dynamic scheduling. Thus the queue of pairs left by the bounded search can vary between runs. A replay must resolve its own queue completely and reproduce the classification counts for every host. Finally, \texttt{verify\_centroid\_full.py} independently reconstructs the universal-offset host partition, checks the disjoint host batches and per-host counts, checks the permutation and gcd conditions on every edge for every deferred pair, and verifies the exact sum of the census counts. The files and reproduction instructions are provided in the ancillary \texttt{order25} directory. No search failure is treated as an obstruction.

\paragraph{Independent evaluation of the branch tests.}
The program \texttt{branch\_check.cpp} compares the two branch decisions used before grouping. An internal test uses only centers of the rooted branch. An external test also includes the centroid. The input consists of the rooted parenthesis words, the centroid partitions and the interval starts. To check completeness, sort the child codes recursively to test distinctness within each size. The required numbers $r_s$ of rooted types follow from $r_1=1$ and
\[
 (s-1)r_s=\sum_{j=1}^{s-1} r_{s-j}\sum_{d\mid j}d r_d.
\]
Indeed $R(z)=\sum_{s\ge1}r_s z^s$ satisfies $R(z)/z=\prod_{d\ge1}(1-z^d)^{-r_d}$ by the multiset construction. Logarithmic differentiation gives the recurrence.

For a branch of order $s$, attach one auxiliary vertex of weight $25-s$ at its root. All original vertices have weight one. Enumerate center subsets of sizes two through five in this augmented tree. A subset of size $k$ is connected exactly when it induces $k-1$ edges. For an internal subset the entire exterior lies in one component, so contraction preserves every component order used in the test. For a subset containing the auxiliary vertex, that vertex represents the centroid as a center. Its block has size $25-s$, but the available offsets must be computed from the \emph{individual} other parts of the centroid partition. At all other centers, compute each incident component weight by traversal after cutting the center edges. Form the attainable sums by adding the component weights one at a time. Apply the two residual-order exclusions in the restricted mode. Singleton center sets within a branch are checked separately, including the restriction at shorter-side offset three.

The comparison search builds block universality directly from gcds. From left to right it chooses an unused block and a concrete universal label at an attainable offset, checking every edge to an already assigned center. Every admissible placement determines such a sequence of choices. Conversely, a complete sequence checks each center edge when its later endpoint is assigned. This gives a second decision procedure independent of the child-support recursion and the precomputed two-center tables.

Both decisions were compared individually whenever invoked by the census, retaining its order of tests and reuse of earlier decisions. Across all $480029$ active hosts there were $2923641178$ internal evaluations and $62013609$ external evaluations. The results agreed in every comparison. For each host the counts removed by the centroid, internal and external tests and the number left over also agreed with the recorded counts.

As a separate check on grouping, \texttt{ungrouped.cpp} uses the same branch predicates and then enumerates surviving rooted types individually in nondecreasing order within each size. It constructs the coprimality relation directly by gcd. For each ordering of the selected blocks it intersects the centroid candidates with the sets of labels adjacent to at least one admissible root in each selected block. The roots are pairwise nonadjacent in the tree, so these conditions suffice. The comparison includes every host with more than $5000$ surviving combinations, every active host with zero-based index divisible by $101$, and nine specified indices covering extreme cases. On the resulting $8989$ distinct hosts, the program counted $137900562$ individual combinations and $83729598$ cross-centroid successes, agreeing separately at each host. This comparison supplements the complete grouped calculation.

\paragraph{Additional checks for trees.}
The directory \texttt{anc/treesII} contains the double-star distance tests, the endpoint repairs, and the order-$25$ interval and packing checks. In particular, \texttt{endpoint\_repairs.py} tests all attachment vertices and intact-leg choices in the exceptional remainders. The rooted verification in \texttt{high\_degree.py} avoids the need to check each high-degree tree against each host lacking a universal label.

\chapter{Verification material for unicyclic graphs}\label{nav:app:unicyclic}

\section{Exact certificate specification}\label{uni:app:certificate}
For $s\in\{1,2,3,4\}$, let a template $p=(p_0,\ldots,p_{s+4})$ be ordered as in the tables. The edges of $T_{1,s,1}$ correspond to
\[
(0,1),(1,2),(2,0),(0,3),(1,4),(2,s+4),\quad (j,j+1)\ (4\le j\le s+2).
\]
For each $1\le a\le P_{s+5}$, the verifier checks that $p$ is a permutation of $0,\ldots,s+4$, that $p_{s+4}=s+4$, and that
\[\gcd(a+p_i,a+p_j)=1\qquad\text{for every edge }(i,j).\]
It records the first successful template in a CSV certificate. This algorithm requires only exact integer arithmetic and the finite tables in the main text. The earlier verification package contains \texttt{triangle\_family\_certificates.csv}. The program \texttt{anc/appendix505/triangle.py} in the present source compares each of its 480 rows with the first successful permutation in Tables~\ref{uni:tab:s12} and~\ref{uni:tab:s34}.
\section{Exact certificates for mixed-cycle terminal gadgets}\label{app:mixed-cycle-certificates}
The certificate file \texttt{cactus\_templates.json} contains offset permutations for all $55$ pairs $(m,d)$ in Theorem~\ref{thm:mixed-cycle-gadgets}, with $3315$ permutations in total. For even $m$, the vertices are ordered as the cyclic vertices $0,\ldots,m-1$, the two vertices of the stem at vertex zero, and the two vertices of the stem at vertex $d$. For odd $m$, the cyclic vertices are followed by the two terminal leaves and the extra leaf at vertex zero. The terminal indices in these orders are $(m+1,m+3)$ for even $m$ and $(m,m+1)$ for odd $m$. Each permutation is checked to be a bijection on $[0,n-1]$ with the two specified extreme offsets.

Let $P=\prod_{p<n}p$ and $U=2^P-1$. Encode a set of residues modulo $P$ by the integer with a one at bit $a$ if residue $a$ belongs to the set. For an offset pair $i<j$, a template is invalid exactly on the union of the congruence classes $a\equiv-i\pmod p$ over primes $p\mid j-i$. The bitset for such a class is exactly
\[
 \frac{U}{2^p-1}\,2^{(-i\bmod p)}.
\]
Indeed, $p\mid P$ and the quotient has ones precisely at positions $0,p,2p,\ldots,P-p$. Taking bitwise unions of these forbidden sets and complementing within $U$ gives the allowed mask for each edge. Intersect the allowed masks for all edges of a permutation, and then take the union over all its permutations. A certificate is valid exactly when the resulting integer is $U$. This is an exact verification of all residue classes simultaneously. The supplied verifier \texttt{verify\_cactus\_families.py} uses this rule independently of the template-generation search.

\begin{table}[htbp]
\centering\small
\begin{tabular}{rrrrr}
\toprule
Cycle length & Distances & Order & Period & Templates \\
\midrule
3&1&6&30&4\\
4&2&8&210&13\\
5&2&8&210&20\\
6&3&10&210&33\\
7&3&10&210&61\\
8&4&12&2310&87\\
9&4&12&2310&107\\
10&5&14&30030&167\\
11&5&14&30030&289\\
12&6&16&30030&512\\
13&6&16&30030&385\\
14&7&18&510510&847\\
15&7&18&510510&790\\
\midrule
Total&55&&&3315\\
\bottomrule
\end{tabular}
\caption{Exact certificate sizes for the mixed-cycle gadgets. The period includes every prime that can divide an edge difference.}
\label{tab:mixed-cactus-certs}
\end{table}
The following pseudocode gives the full logical certificate check. All operations on masks are bitwise integer operations.
\begin{lstlisting}[basicstyle=\ttfamily\small]
for every prescribed (m, d):
    E, n, L, R = gadget(m, d)  # as defined above
    primes = all primes p < n
    P = product(primes)
    U = (1 << P) - 1
    covered = 0
    for f in certificate[m, d]:
        assert sorted(f) == list(range(n))
        assert f[L] == 0 and f[R] == n-1
        valid = U
        for x, y in E:
            i, j = sorted((f[x], f[y]))
            bad = 0
            for p in primes:
                if (j-i) % p == 0:
                    bad |= (U // ((1 << p)-1)) << ((-i) % p)
            valid &= U ^ bad
        covered |= valid
    assert covered == U
\end{lstlisting}
The masks may be precomputed for each offset pair, as in the program. Table~\ref{tab:mixed-cactus-certs} records the checked certificates by cycle length.

\section{Exact certificates for two-leaf unicyclic graphs}\label{app:two-leaf-certificates}

\subsection*{Terminal detours and the three-prime bridge}
The program \texttt{verify\_terminal\_detours.py} checks the finite part of Lemma~\ref{lem:three-nearby-terminal-primes} by trial division. For the $118$ odd sizes $1149\le D<4000$ not already covered by a prime within fourteen units below $D$, the three preceding primes give $354$ cases. The program independently chooses the least suitable even $k$, verifies the prime inequalities and the size inequality with $H=h+10$, and obtains minimum slack $556$. This is the only new finite arithmetic input to the complete odd-cycle classification.

The same program also assembles both terminal constructions on representative widths, prime and prime-power jumps, various arm parities, every possible forbidden index and forced two-label reserves. It checks the ordered paths, parity, coprimality, cardinalities, terminal positions and the dyadic landing conditions in $27\,424$ direct assembly checks and $5020$ additional checks of the three arm-size reduction cases. It verifies the numeric edges of Figure~\ref{fig:terminal-detours}. These assembly checks are supplemental; the detour choice, interval completion and arm extension arguments in the proofs hold for arbitrary parameters. The earlier $2400$ fixed-width repair paths remain the only local path certificates needed for the repetitive ladder.

\subsection*{Two-factor scaffolds and ladder repairs}
The format of \texttt{two\_factor\_scaffolds.jsonl} is the same as that of the following boundary-scaffold certificate, except that the forbidden index field is an integer bitmask: its two set bits are the two forbidden rung indices. The program \texttt{verify\_two\_factor\_scaffolds.py} checks every scaffold and the complete set of two-element masks for every admitted residue of $q$ and $a$, adding reflected rows for $(1,1)$ and allowing shorter valid stem profiles. There are $63$ profiles, $261\,932$ scaffolds, and $331\,170$ symbolic cases. The same program factors the relevant integers to verify that $1149$ is the first odd $D>99$ not covered by the prime-power and two-factor arithmetic conditions.

In \texttt{ladder\_patches.json}, a record specifies the width, forbidden column, extra-vertex choice (empty, prefix, or suffix), the residues of $A$ and $q$ modulo $30$, the starting row, and the ordered list of $(\text{row},\text{column})$ pairs of its path. The program \texttt{verify\_ladder\_patches.py} verifies every one of the $2400$ symbolic cases independently: the path uses precisely the specified vertices with the prescribed endpoints, and its edges arise only from good rungs or same-row odd differences supported on three and five. It additionally checks $5552$ actual assembled boundary paths on varied ladder widths, including the two-label reserve when the upper endpoint is divisible by three. This last group is a check of the assembly, not an exhaustive computational proof of all widths. The proof in Theorem~\ref{thm:uniform-ladder-forks} extends the fixed repairs by ordinary consecutive column steps for any width.

The finite arithmetic bridge for Corollary~\ref{cor:all-D-small-arms} tests each odd $903\le D<4000$. For each $D$ whose preceding prime is more than fourteen units away it calculates the least suitable even $k$ and verifies the required inequality at the worst-case sum $\lfloor D/7\rfloor$. There are $125$ such values and the minimum slack is $14$. For the remaining values the earlier prime-power-neighborhood result applies.

\subsection*{Symbolic boundary scaffolds}
For Theorem~\ref{thm:prime-boundary-scaffolds}, the file \texttt{boundary\_scaffolds.jsonl} contains one record per profile $(h,\text{type},\ell)$, where $\ell$ is null for the stem-completion profile. The types $1,\ldots,7$ in order mean $(1,1),\allowbreak(2,2),\allowbreak(1,3),\allowbreak(1,2),\allowbreak(3,2),\allowbreak(1,4),\allowbreak(3,3)$. For each record the threshold specifies the minimum even stem length for which the stem profile is used, or is null for mixed common-root profiles. A row specifies $(q\bmod30,a\bmod30,k,L,R)$, then the two arm and stem paths in local vertex indices. For cycle completion the row also specifies the port side (zero for left, one for right) and the local cycle path. Indices are zero-based in the ordered boundary list
\[
 a,\ldots,a+L-1,\ C-R+1,\ldots,C .
\]
For cycle completion the endpoints of the local cycle path connect to the two adjacent labels in $J$ at the chosen boundary, in order from that boundary inward. The stored arm path runs from one leaf through the branch to the other, and the stem begins at that branch.

The program \texttt{verify\_boundary\_scaffolds.py} reconstructs each expected symbolic profile. It verifies every local edge's difference support or prime-power rung, the distinctness and coverage of path vertices, the prescribed terminals and the middle-interval ports. It tests the parity of the remaining interval and that it always has at least three labels for $D>99$. For $(1,1)$ only, the reflection takes residue $a$ to $-a-q-c\pmod{30}$ and forbidden index $k$ to $c-k$ (or retains $-1$). The program checks that the union with reflected rows covers every case. For each short-stem profile it also permits a verified stem scaffold whose length fits the shorter stem. The exact totals are $169$ profiles, $248\,289$ scaffolds and $277\,920$ symbolic cases. It also certifies the first size $903$ outside the combined small-size and prime-power arithmetic conditions for odd $D$. This finite verification is independent of any upper bound on the actual prime power $q$ or the order of the resulting graph.

\subsection*{Shared tripod covers by cycle closure}
The complete finite certificate for Theorem~\ref{thm:shared-fork-99} is stored in two files: \texttt{shared\_\allowbreak fork\_\allowbreak profiles.json} and \texttt{shared\_\allowbreak fork\_\allowbreak templates.bin}. The common vertex order is $p_0,\ldots,p_{D-1}$ followed by the vertices of the first arm outward from the branch and then the second arm outward. A row contains $D$, the core arm type, the required parity, the prime support, the list of cycle lengths, and the byte offset and number of permutations. For each permutation the binary file records its $n$ offsets in this order, one unsigned byte per offset (all are less than $104$). The type \texttt{arm=3} means $(u,v)=(1,2)$; the other types have $(u,v)=(1,1)$ or $(2,2)$ respectively. The parity field $-1$ denotes both starting parities.

The program \texttt{verify\_shared\_forks.py} independently reconstructs every profile, checks the permutation and prescribed terminals, and rejects any unsupported tree-edge difference. For every supported closing-edge difference it intersects the tree mask with the closing-edge mask, taking the union for each $m$ separately. A permutation with an unsupported difference for one closure is not used for that closure. The verifier checks equality with the required parity mask for each profile and each cycle length. It also checks that the metadata exhaust the specified parameter range and that the binary data are read exactly once. The mask arithmetic is the same as in Appendix Section~\ref{app:mixed-cycle-certificates}, but with the declared restricted support rather than all primes up to the order. The exact certificate totals are
\begin{center}\small
\begin{tabular}{lrrrr}
\toprule
Type & Profiles & Cycle/profile pairs & Permutations & Residue cases\\
\midrule
even cycle &168&4620&302538&21400785\\
odd cycle &38&1216&98687&1850940\\
mixed common root &19&19&7348&25515\\
\midrule
Total&225&5855&408573&23277240\\
\bottomrule
\end{tabular}
\end{center}
The permutations are shared over cycle lengths within a profile. The optional generation sources use a heuristic search for the next uncovered residue and are not part of the proof; only the exact period-mask verifier is required. The binary encoding is lossless and needs no external packages.

The alternating graft of Lemma~\ref{lem:even-shorter-mixed} uses $378$ length pairs. For the nineteen special pairs the following reproducible test covers $21945$ residues. For each even $b=0,2,\ldots,2308$, loop over the indicated primes $q$, both directions and $p=3,5,7$, accepting the first triple satisfying the displayed conditions. The file \texttt{anc/graft/check.py} implements these tests and checks the prime choices and exceptional paths. The linear dominance and effective cutoff arithmetic is checked independently by \texttt{verify\_linear\_odd\_forks.py}. The prime-separated ladder and mixed reversal constructions, finite equal-length-window tests (including all $120120$ odd residue classes across the eight exceptional pairs), and the new stem arithmetic are verified in \texttt{verify\_ladder\_odd\_forks.py}.

\subsection*{Terminal and residual certificates}
The files for the opening section are in \texttt{anc/cores}. The buffered-branch and parity-terminal certificates are checked by the program \texttt{verify\_buffered\_forks.py}. The buffered file \texttt{buffered\_fork\_certificates.json} stores the sixteen types $(r,k)$ of Lemma~\ref{lem:buffered-fork}, with the path numbered $0,1,\ldots,r+k$ from the reserved long-arm tip towards the short-arm leaf. The verifier includes the two formal offset edges $(-1,f(k))$ and $(f(0),n)$; the period includes the primes up to $n$, not merely the primes below $n$. The other file, \texttt{two\_leaf\_parity\_terminal\_}\allowbreak\texttt{certificates.json}, uses the structural vertex order specified below. Its mode $0$ requires the upper terminal on all starts, mode $1$ requires both terminals on all starts, mode $2$ requires both terminals on even starts, and mode $3$ requires both terminals on odd starts. There are $306$ types and $18551$ permutations, covering $20316132$ designated type--residue pairs. The two files are independent of the unrestricted finite-order certificates.

The cyclic vertices are $0,\ldots,m-1$, followed by the $\ell$ stem vertices and then the two arms in order away from their attachment. For $A$ take $\ell=0$ and roots $0,d$. For $F$ both arms start at the last stem vertex, or at zero if $\ell=0$.

The verifier \texttt{check.py} enumerates the tuples of Theorem~\ref{thm:two-leaf-small}, applies its two structural reductions and checks that the keys in \texttt{residual.json} are exactly the remaining tuples, each occurring once. For each offset edge $i,j$ it forbids the residues $-i\bmod p$ for primes $p\mid i-j$. Intersecting allowed masks over edges and taking their union over bijections covers every start modulo $\prod_{p<n}p$, where $n$ is the order. The residual counts at orders $9,11,13,15,17,18,19$ are $1,3,7,13,22,15,72$, respectively, giving $45482430$ graph--residue pairs.

The following local certificate also controls an outgoing edge when the long arm is to continue consecutively.

\begin{lemma}[Buffered branch blocks]\label{lem:buffered-fork}
For $1\le r\le16$ put $k=1$ if $r=1$ or $16$, and $k=2$ otherwise. Let $P$ be the path $v_0v_1\cdots v_{r+k}$, with distinguished branch vertex $v_k$. For every integer $A$ there is a bijection $f$ onto $[A,A+r+k]$ satisfying the internal coprimality conditions and
\[
 \gcd(A-1,f(v_k))=\gcd(f(v_0),A+r+k+1)=1.
\]
\end{lemma}
\begin{proof}
Write $n=r+k+1$. The path edges have label differences at most $n-1$, and the two formal boundary edges have differences at most $n$. Hence it suffices to cover the period $\prod_{p\le n}p$. The offset permutations in Appendix Section~\ref{app:two-leaf-certificates} cover this full period for each of the sixteen stated types. They are checked independently for bijectivity and all $n+1$ internal and formal edges together. The certificate comprises $1049$ permutations and covers $1657176$ type--residue pairs in total. This proves the assertion for every integer $A$ by periodicity.
\end{proof}

\subsection*{Even-cycle interior splits}
The program \texttt{verify\_even\_fork\_splits.py} independently checks the exact arithmetic of the central-primorial attachment and the stem-split construction, including signed reflection and the prime-product cutoff in Corollary~\ref{cor:even-fork-cycle-cutoff}. The finite inequality for the primorial is exact; the general split, Hamiltonicity and coprime-access arguments in the main text are symbolic.

\subsection*{Completion of the even-cycle positive-stem classification}
The program \texttt{verify\_complete\_even\_forks.py} checks the finite small-cycle prime products of Lemma~\ref{lem:small-even-fork-prime-product}, the odd-prime-power choices for the small cycles, the smooth subtraction and the exact numerical inequalities in the large-cycle proof, and the full labeling in Figure~\ref{fig:complete-even-fork-four-cycle}. The unbounded prime-product estimate itself follows symbolically from Kanold's bound; the check of the initial finite prime products does not enumerate any large intervals.

\subsection*{Even common-root shifts and prime-color partitions}
The program \texttt{verify\_even\_common\_roots.py} constructs the exact prime-color formulas of Lemma~\ref{lem:prime-color-partition-finite} using a prime-factor sieve and proves their unsatisfiability by exhaustive unit propagation and binary branching. It also checks the explicit obstruction at difference $903$, samples the shifted cycle constructions with exact gcd arithmetic, and checks the two numerical products in Theorem~\ref{thm:even-common-million}. The certificate ranges concern reduced odd differences, not graph orders and not the lengths of the two arms.

The program \texttt{verify\_complete\_common\_roots.py} checks the overlapping-block endpoint alternatives, the primorial-reference prime-window inequalities, and exact arithmetic attachment examples for Lemma~\ref{lem:common-primorial-access} and Theorem~\ref{thm:even-common-complete}. It also verifies representative full labelings. The proof of the unrestricted theorem uses the earlier finite certificate only in the already established small-cycle range.

The program \texttt{verify\_distinct\_arc\_layouts.py} checks the crossed-arc residue criteria, the shifted bad-middle constructions, the rational inequalities of the two-boundary sieve and representative full labelings for the overlapping-edge and central-splice methods.

The program \texttt{verify\_adjacent\_shifts\_odd.py} checks the least-missing-prime prefix arithmetic, the one- and two-label shift tests, the exceptional parity-sensitive layouts, the composite-jump estimates, and representative full labelings for the adjacent-root theorems.

In \texttt{anc/four\_leaf}, the program \texttt{verify\_four\_leaf\_trees.py} checks
the 676 short odd-arm cases in Lemma~\ref{lem:four-spider-landing},
the illustrated overlap labelings and the exceptional endpoint paths.
The program \texttt{verify\_four\_even\_legs.py} verifies the 2940
rows of \texttt{four\_even\_terminal\_cores.csv}, the 210 center
cases and the exceptional repairs for Theorem~\ref{thm:four-spider-even}.
The long prime windows follow analytically. The program
\texttt{placements.py} compares the arithmetic conditions of
Theorem~\ref{thm:five-leaf-prime-power} with direct enumeration
of the four tests on finite periods.

The file \texttt{five\_leaf\_terminal\_tripods.csv} contains $58495$ exact rows. The program \texttt{verify\_five\_leaf\_trees.py} checks every row, complete congruence coverage of the $309$ profiles of Lemma~\ref{lem:five-leaf-terminal-profiles}, the prescribed-terminal obstruction, and independent overlap, prime-power and movable-gap constructions. The two-terminal certificates support arbitrarily long exterior legs by the graft theorem, rather than bounding the orders of the five-leaf trees.

The file \texttt{exterior\_gap\_cores.csv} supplies $18384$ exact rows in $87$ profiles. The program \texttt{verify\_complementary\_gaps.py} checks the core offsets, complete residue coverage, the complementary prime-power windows and the small-prime exterior windows, together with independent full labelings. The unbounded gap constructions then use the checked arithmetic conditions and the interval Hamiltonicity theorem.

The file \texttt{two\_sided\_five\_leaf\_cores.csv} supplies $26050$ exact rows in $124$ complete profiles. The independent verifier \texttt{verify\_two\_sided\_cores.py} checks the prescribed terminal labels, the tip condition, prime support and all residue classes, and the shifted-gap arithmetic for every positive even order below $100$. It also checks independent complete labelings of both adjacent-branch constructions on both order parities.

\chapter{Four templates for adjacent branches}\label{app:adj-four}
We prove the upper bound in Theorem~\ref{thm:adj-four}. Write $X,O,Y$ for the branch vertices, allowing the two outer branches to be interchanged. Four even paths leave the outer branches and one odd path leaves $O$. We partition intervals of offsets among these five paths and the three branch vertices. Each of the two rows for a given tree defines a single template. We check the union of their valid starting classes.

\paragraph{Choice of paths.} Choose one exterior path at each of $X,Y$ for the lower end of the offset interval. Call their lengths $L\le M$ and their branches $X,Y$ in this order. Sort the remaining paths by lengths $A\le B\le C$. Their attachment word $w$ lists the corresponding branches, using $0,1,2$ for $O,X,Y$. Write $\ell=2k+1$.

\section{Growing three paths, then two}\label{sec:adj-four-2}
\paragraph{Local offsets.} At the current interval extreme $z$ a listed entry $x$ means $z+\epsilon x$, with $\epsilon=-1$ at the lower end and $+1$ at the upper end. All lists run outward from the current path tips. A repeat appends the local positions $1,\ldots,22$ and resets the extreme to $z+22\epsilon$. The notation $[a,b]_\ast$ below means the consecutive list from $a$ to $b$, in either direction, including both endpoints.

\paragraph{Two paths.} Their tips have local positions $-1,0$ in some order. Use the row giving their positions in shorter, longer order.
\[
\begin{array}{c|l|l}
\text{Positions}&\text{Shorter}&\text{Longer}\\\hline
(-1,0)&[10,1]_\ast,[12,21]_\ast&11,22\\
(0,-1)&[1,9]_\ast,[20,11]_\ast,22&10,21
\end{array}
\]
This adds $(20,2)$ edges and restores the same positions. The lower pair uses this operation only when $L\ge16$. The upper pair uses it directly or after the three-path stage. The endpoint rows described in Section~\ref{sec:adj-four-6} need neither operation.

\paragraph{Three paths.} The upper tips have local positions $-2,-1,0$. The shortest upper arm $A$ is at $-2$ or $0$. Read the following columns by position, independently of the order of $B,C$.
\[
\begin{array}{c|lll}
 A\text{ at}&-2&-1&0\\\hline
 -2 &[9,1]_\ast,[12,20]_\ast&10,21&11,22\\
 0 &9,20&10,21&[1,8]_\ast,[19,11]_\ast,22
\end{array}
\]
This adds $(18,2,2)$ edges in $A,B,C$ order. In both tables the lists partition $1,\ldots,22$, and the exits are the incoming positions plus 22. Every difference including the incoming joins is one or eleven.

\paragraph{Endings.} After the prescribed repeats of a stage, append its finite ending lists, using the updated extreme. The lists partition an initial interval $1,\ldots,t$ of local offsets. Empty lists are allowed. After the upper three-path stage, $A$ is complete and $B,C$ occupy the two highest positions. After a two-path stage the longer path has its tip at the extreme. Complete that path consecutively to the desired length. All remaining differences are one.

\paragraph{Independence of the ends.} The lower and upper operations add disjoint intervals outside the initial core. Translating the resulting minimum to zero gives a permutation. All choices depend only on the tree and the chosen row. In particular, fixing one row fixes a single permutation before the start is specified.

\paragraph{Common start.} For an odd start $s$, put $D=s+L+M$, also odd. Let $e$ be the number of initial vertices on the two lower arms. Here $s$ denotes the start. A core offset $x$ receives $D-e+x$ because the lower extension inserts $L+M-e$ new offsets below the core. The reference $D$ is common to both rows even if their initial sizes differ.

\section{From a finite row to infinitely many trees}\label{sec:adj-four-3}
\paragraph{Data.} For $L\ge16$ and $\ell\ge13$, each row of \texttt{long.json} contains thirteen lists. The first six partition $0,\ldots,n_0-1$. They give the offsets at $O,X,Y$ and the five prefixes in $L,M,A,B,C$ order. The seven endings are for $L,M$, then $A,B,C$, then $B,C$. Write $l,m,\alpha,\beta,\gamma$ for the prefix length plus all ending lengths on each path.

\paragraph{Length equations.} For the lower pair, upper triple and upper pair respectively, take repeat counts
\[
 i=\frac{L-l}{20},\qquad j=\frac{A-\alpha}{18},\qquad
 h=\frac{B-\beta-2j}{20}.
\]
The row works in length precisely when these are nonnegative integers and
\[
 m+2i\le M,\qquad \gamma+2j+2h\le C.
\]
The two differences from the upper limits are the lengths of the final consecutive tails. To enforce integrality, use the key
\[
 \left(w,\quad L\bmod20,\quad A\bmod18,\quad
       (B-2\lfloor A/18\rfloor)\bmod20\right).
\]
The checker matches this key to the same expression with $l,\alpha,\beta$ in place of $L,A,B$. Indeed, if $A=\alpha+18j$, then $\lfloor A/18\rfloor-\lfloor\alpha/18\rfloor=j$, giving exactly the congruence for $h$. There are $6\cdot10\cdot9\cdot10=5,400$ keys because the parities of $A,B$ are determined by $w$. Each key has two rows.

\paragraph{Least representatives.} Take $M=L$ and $C=B$ as numerical lower bounds. Increasing $L$ by 20 costs two edges on $M$. Increasing $B$ by 20 costs two on $C$. When $A$ increases by 18, the least admissible $B\ge A$ increases by $2+20t$ with $t\ge0$ since the former minimum was below $A+20$ and the residue shifts by two. In fact if $B=A+r$ with $0\le r<20$, the new minimum is $B+2$ for $r\ge16$ and $B+22$ otherwise. Thus $j,h$ increase by $1,t$ and the required last length grows by $2+2t$. It suffices to test the least representatives. Larger $M,C$ only add consecutive edges.

\paragraph{Local verification.} Check the core and, at each stage, one repeat and the endings separately from the same tips, including incoming edges. Advance using the endings alone. All later copies and joins are translated by multiples of 22. Except for the variable moduli in Section~\ref{sec:adj-four-6}, for every tested edge $xy$, the checker requires $|x-y|=2^u11^v$ with $u,v\ge0$. Since a common prime divisor divides the difference, the test
\[
 \gcd(D-e+x,D-e+y)=1
\]
depends only on $D\bmod22$. The intersection of the passing classes over all tested edges is the row's guarantee. A union of two such sets covering all eleven odd classes suffices, even if a tested repeat is unused. Consecutive tails require no test. This verifies all edges because a repeat restores the incoming tip positions relative to the new extreme. In particular, a later stage differs from the tested one only by a common multiple of 22 on that end.

\section{Choosing the lower pair}\label{sec:adj-four-4}
\paragraph{First test.} For $\ell\ge15$, in each long key take the least $L\ge16$ and $A\ge15$ in their classes, and the least $B\ge A$ in the prescribed class, with $M=L,C=B$. The two length tests pass in 5,394 keys. The six exceptions are
\[
\begin{gathered}
(201,16,16,17),\quad (210,16,0,16),\quad (210,16,4,18),\\
(210,16,16,0),\quad (210,16,16,16),\quad (210,16,16,18).
\end{gathered}
\]
For keys beginning with branch 2 and $L\equiv16\bmod20$, both tests pass with $M\ge36$ and $A\ge36$, including $L=16$. The function \texttt{long\_cases} in \texttt{anc/five\_leaf/audit.py} checks both $L=16$ and $L=36$ with $M=36$ at the least admissible $A\ge36$ and $B\ge A$ for each such key.

\paragraph{Choice of arms.} For $\ell\ge15$, write the two exterior pairs as $x\le x'$ and $y\le y'$ with $x\le y$, breaking a tie by $x'\le y'$. Initially choose $x,y$ for the lower end, breaking ties upstairs in favor of branch 1. If $x'\le y'$, the upper word cannot begin with 2. Otherwise $x<y$. A possible exception requires $x\equiv16\bmod20$ and $A=y'$. If $y\ge36$, the strengthened test applies. If $y<36$, choose $x',y$ for the lower end. Then $L=y$ lies strictly between 16 and 36, avoiding all six exceptions.

\paragraph{Middle length 13.} Keep $x,y$ below. Now $A=13$ and $B\ge L$. For word 021 one also has $B\ge18$, since the tie convention precludes $y'=16<x'$. For each applicable key the length tests pass at the least $L\ge16$ and least such $B$, taking $M=L,C=B$. Increasing $L$ can only raise the lower bound on $B$. 

\paragraph{Middle lengths 1 through 11.} Keep the middle path complete. Take one exterior arm at each branch for the lower pair and the others for the upper pair $R\le S$. Sort each pair independently, breaking ties by input order. Let $t=1$ if $R$ starts at $X$ and $t=2$ otherwise. The $6\cdot2\cdot10^2=1,200$ keys in \texttt{short.json} are
\[
 (\ell,t,L\bmod20,R\bmod20).
\]
The ten lists give the branch offsets, the middle path, prefixes in $L,M,R,S$ order and four endings in that order. Use the two-path operation at each end.

\paragraph{Length test.} For either pair $p\le q$ with effective lengths $u,v$, put $p_0=16+((p-16)\bmod20)$. The checker verifies
\[
 i_0=(p_0-u)/20\in\mathbb Z_{\ge0},\qquad v+2i_0\le p_0.
\]
For $p=p_0+20r$, take $i_0+r$ repeats. The second path uses at most $p_0+2r\le q$ edges before its consecutive tail. The same local test as in Section~\ref{sec:adj-four-3} verifies coverage.

\section{Choosing the companion at the opposite branch}\label{sec:adj-four-5}
\paragraph{Lower end.} Let $L\in\{2,4,6,8,10,12,14\}$ be the shortest exterior length and call its branch $X$. For $L=2$ break ties in favor of the smaller other exterior length. At $Y$ take the longer exterior path for $M$, breaking ties arbitrarily. Sort the three remaining paths by length as above. Write $P$ for the upper length at $Y$. Then $M\ge P$, and $B\ge L$ since at least two upper paths are exterior.

\paragraph{Initial interval.} Use the table for $L$, for example \texttt{fixed2.json}. The first six lists partition $0,\ldots,n_0-1$ into the branch offsets and five nonempty prefixes in $L,M,A,B,C$ order. The first path is complete. The companion prefix has length $m$ and ends at zero. Let $A_0,B_0$ be the least lengths in the class under consideration, treating a split endpoint separately. For $L=2,4$ require $m\le P_0$, the least upper length at $Y$ in the key. Compute it from $A_0,B_0,C_0$, taking $C_0=B_0$ if $w$ begins with 0 and $C_0=B_0+1$ otherwise by parity. For $L=A=2$ with $w$ beginning with 2 use $m\le B_0$ instead, as proved in Section~\ref{sec:adj-four-6}. For $L=6$ and $w$ beginning with 2 require $m\le A_0$. For remaining cases require $m\le L$. Thus $m\le M$. Append $-1,\ldots,-(M-m)$, taking the empty list for equality. A core offset $x$ receives
\[
 s+M-m+x=D-e+x,\qquad D=s+L+M,\qquad e=L+m.
\]
The final five lists are the endings for $A,B,C$ and then $B,C$. Define
\[
 q=\begin{cases}
 18& L=4\text{ and }w=201,\\
 24& L=6\text{ and }w\in\{201,210\},\\
 13& L=14,\\
 16&\text{otherwise}.
 \end{cases}
\]

\paragraph{Three upper paths.} For $A\ge q$ use the 540 keys per $L$ given by
\[
 (w,A\bmod18,(B-2\lfloor A/18\rfloor)\bmod20).
\]
At the least $A\ge q$ and least $B\ge A$ in these classes, both rows pass the upper tests in Section~\ref{sec:adj-four-3} with $C=B$ as a numerical bound. The same monotonicity argument applies, since $q$ is fixed within the key.

\paragraph{Two upper paths.} For $A<q$, keep $A$ complete and leave the three triple endings empty. Use $(w,A,B\bmod20)$ and take the least $B_0\ge\max(A,L)$ in this class, subject to the splits in Section~\ref{sec:adj-four-6}. The pair test requires
\[
 h_0=(B_0-\beta)/20\in\mathbb Z_{\ge0},\qquad \gamma+2h_0\le B_0.
\]
For $B=B_0+20r$, use $h_0+r$ repeats. The final path needs at most $B_0+2r\le C$ edges before its consecutive tail.

\paragraph{Counting at two.} For $A<16$ the two words beginning with 0 allow eight odd lengths each, the other four seven even lengths each. Each gives ten classes for $B$. Thus there are $10(2\cdot8+4\cdot7)=440$ fixed keys and $540+440=980$ keys before splitting.

\section{Two short arms at opposite branches}\label{sec:adj-four-6}
\paragraph{The companion estimate.} Suppose $L=A=2$ and $w$ begins with 2. Then both $X$ and $Y$ have an exterior path of length 2. Write $U$ for the other exterior length at $X$. Our tie rule gives $M\ge U$. Since $U$ is either $B$ or $C$, we obtain
\[
 m\le B_0\le B\le U\le M.
\]
For example, at $(w,A,B)=(210,2,8)$ the two prefixes have lengths 1 and 7. The weaker bound $M\ge A$ alone would not justify the second prefix. In every other case in Section~\ref{sec:adj-four-5} the required bound follows from $M\ge P$ and the fact that the least $A,B,C$ are simultaneous lower bounds, by the monotonicity in Section~\ref{sec:adj-four-3}.

\paragraph{Splitting a class.} Let $B_*$ be the least allowed $B$ in a fixed key. For each listed $(A,B_*)$ use a separate endpoint pair at $B=B_*$. Both $A,B$ are complete, the five endings are empty and the prefix of $C$ has length at most $B_*$ and ends at the maximum. Complete $C$ consecutively. For $B>B_*$ use the regular pair with $B_0=B_*+20$ in Section~\ref{sec:adj-four-5}.

\paragraph{The forty endpoints at $L=2$.} The columns give the prime $p$ for the endpoint pair. Each entry is $(A,B_*)$.
\begin{center}
\footnotesize\setlength{\tabcolsep}{4pt}
\begin{tabular}{@{}clll@{}}
\toprule
$w$ & $p=3$ & $p=5$ & $p=7$\\\midrule
012 &$(1,2),(1,6)$&$(1,4),(3,4),(3,6),(5,6)$&\\
021 &$(1,2),(1,4),(1,6),(3,4)$&$(1,8),(5,6)$&\\
102 &&$(2,3),(4,5)$&$(2,5),(2,13)$\\
120 &$(2,2),(2,6),(4,4)$&$(2,4),(2,10),(4,6),(6,6)$&$(2,12)$\\
201 &$(2,3),(2,5)$&$(2,7),(2,11),(4,5),(4,7),$&$(2,13)$\\
&&$(4,13),(6,7)$&\\
210 &$(2,2),(2,4),(2,6),(4,4)$&&$(4,6),(4,12),(6,12)$\\\bottomrule
\end{tabular}
\end{center}
\paragraph{Changing the prime.} No block is repeated at an endpoint. Both extensions use only consecutive integers, so the prime 11 in the block construction imposes no constraint here. Check that every core difference is $2^u p^v$. The gcd test in Section~\ref{sec:adj-four-3} now depends only on $D\bmod 2p$. For each pair its two sets must cover all $p$ odd classes. There are 15, 18 and 7 pairs for $p=3,5,7$, respectively. All regular pairs retain modulus 22.

\paragraph{Other endpoints.} Here $p=11$. The table lists $(A,B_*)$.
\begin{center}
\begin{tabular}{@{}cll@{}}
\toprule
$w$&$L=4$&$L=6$\\\midrule
012 &$(1,4),(1,6),(3,4),(3,6),(5,6)$&$(1,6),(3,6),(7,8)$\\
021 &$(1,4),(3,4),(3,6),(3,8)$&$(1,6)$\\
102 &$(4,5),(4,13)$&$(6,9)$\\
120 &$(4,4),(4,6),(4,8),(4,10)$&$(6,6),(6,8)$\\
201 &$(4,5),(4,11),(6,7)$&$(6,7)$\\
210 &$(4,4),(4,6),(4,12),(6,6)$&$(6,6)$\\\bottomrule
\end{tabular}
\end{center}
At $L=8$ the sole split is $(w,A,B_*)=(012,5,8)$. There are no further splits.

\section{The smallest tree and the certificate counts}\label{sec:adj-four-7}
\paragraph{Order twelve.} Take $L=M=B=C=2$, $A=1$, $w=012$. The two rows below give core offsets in path order, starting at the branch end. The last column records the passing odd classes modulo 6.
\[
\begin{array}{c|ccccc|c}
(O,X,Y)&L&M&A&B&C&D\\\hline
(3,4,1)&5,6&0&2&7,8&9&1,3\\
(3,6,1)&5,2&0&4&7,8&9&5
\end{array}
\]
Each row uses $0,\ldots,9$ exactly once. Append $-1$ to $M$ and $10$ to $C$ and translate by one. Thus $e=3$ and $D=s+4$. In both rows even differences join odd labels for odd $s$. In the first row the only difference divisible by 3 is on the edge with offsets $4,7$, excluding $D\equiv5\pmod6$. In the second row the edges with offsets $3,6$ and $5,2$ exclude $3$ and $1$, respectively. The two reflected rows cover even starts.

\paragraph{Extension of the example.} The same two cores work for arbitrary even $M,C\ge2$ with $L=B=2$ and $A=1$. Append $M-1$ decreasing and $C-1$ increasing offsets and use $D=s+2+M$. This illustrates why a finite endpoint pair covers an infinite family.

\paragraph{Verification summary.} In \texttt{anc/five\_leaf}, run \texttt{python3 audit.py} to verify the full tables, including all joins and residue covers. The columns below count certificate pairs by upper construction.
\begin{center}
\begin{tabular}{@{}lrrrr@{}}
\toprule
Exterior minimum & Triple stage & Pair only & Endpoint & Total\\\midrule
At least 16 &5,400&1,200&0&6,600\\
14 &540&120&0&660\\
12 &540&240&0&780\\
10 &540&280&0&820\\
8 &540&320&1&861\\
6 &540&440&9&989\\
4 &540&410&22&972\\
2 &540&440&40&1,020\\\midrule
Total &9,180&3,450&72&12,702\\\bottomrule
\end{tabular}
\end{center}
Each row is checked by eliminating the odd classes of $D$ forbidden by its edges. For a difference divisible by $p$, the edge starting at offset $x$ forbids $D\equiv e-x\pmod p$. For an even difference the verifier requires $x-e$ even, so both labels are odd. The two forbidden sets must be disjoint. The file \texttt{audit.py} uses only the nine tables and the Python standard library.

The length estimates and residue checks provide the two odd-start templates in every case, completing the proof of Theorem~\ref{thm:adj-four}.

\section{Verification for an even middle leg}\label{sec:even-middle-audit}
The files for Theorem~\ref{thm:even-middle-finite} are in \texttt{anc/even\_middle}. Run \texttt{python3 verify.py} in that directory. Sorting the two legs at each outer branch and then the resulting pairs lexicographically gives one representative per isomorphism type. Indeed the middle branch is the unique degree-three vertex adjacent to two degree-three vertices. The other symmetries only exchange the outer branches or exchange the two legs there. The verifier enumerates positive even lengths with sum at most 34, checks exact agreement with \texttt{finite.json}, and tests every permutation and edge directly. The numbers of types are
\[
\begin{array}{c|rrrrrrr}
n&13&15&17&19&21&23&25\\\hline
\text{Types}&1&2&5&9&17&27&43\\[2pt]
n&27&29&31&33&35&37&\\\hline
\text{Types}&63&92&127&174&230&302&
\end{array}
\]
This gives 1,090 two-row covers and two three-row covers.

\paragraph{Excluding two rows.}
For $n=23,29$ and each odd prime $p<n$, put
$R_p=\{0,\ldots,\min(p,n-p)-1\}$. Every nonunit edge in a prime-power row has its smaller endpoint at most $n-1-p$, so its residue belongs to $R_p$. Given $S\subseteq R_p$, join offsets $i<j$ in the host if $j-i=1$, or if $j-i$ is a positive power of $p$ greater than one and $i\bmod p\in S$. Call $S$ feasible if the host contains a spanning copy of the tree. This is exactly the condition that some row marks a subset of $S$.

The host is bipartite by parity. The class of $O$ has one fewer vertex than the opposite class, so $O$ must have odd offset. Enumerate its possible images and unordered pairs of neighbors for $X,Y$. At each outer branch choose an unordered pair of unused neighbors and then one distinct unused successor for each. The two outer configurations must be disjoint. These symmetry reductions use the four equal exterior lengths. It remains to find a path from $O$ visiting all unused offsets exactly once. Recursively try each unused neighbor of the current tip, recording the result by tip and unused set. If two or more unused vertices have degree at most one in the graph on the tip and unused vertices, completion is impossible, since only one endpoint is available besides the tip. The empty unused set gives success.

Enumerate $S$ in increasing size, skipping supersets of previously found feasible sets. This retains every inclusion-minimal feasible set by monotonicity. The counts are
\[
\begin{array}{c|rrrrrrrr}
 n\backslash p&3&5&7&11&13&17&19&23\\\hline
 23&3&4&7&0&0&0&0&\text{--}\\
 29&3&5&10&8&4&0&0&0
\end{array}
\]
The verifier checks pairwise intersection within every entry. The empty set cannot be feasible because its host is a path. Hence no disjoint pair exists, including equal sets.

\paragraph{Additional infinite families.}
The file \texttt{terminal.json} gives 99 certified instances of the extension argument of Theorem~\ref{thm:even-middle-free}, including its two displayed seeds. The 96 opposite-branch profiles have seed lengths $(2,b,2,d;\ell)$ with the first and third legs variable. The three same-branch profiles have lengths $(2,2,2,d;\ell)$ with the first two variable. In each row the two designated tips occupy the two extrema in the same order. For either leg one may delete its tip to obtain length one, or retain it and extend it consecutively to any length at least two. Thus each listed profile gives complexity two for every positive choice of the two variable lengths.

\section{Three templates with two fixed exterior legs}\label{sec:two-fixed-audit}
We prove the remaining upper bound in Theorem~\ref{thm:two-fixed-legs}. Denote the even lengths by $4\le x\le y$ for the variable exterior legs and $l\ge4$ for the middle leg. The order is $n=7+x+y+l$. Let $t=0$ if the variable exterior legs share a branch and $t=1$ otherwise. For each placement a finite table assigns three rows to every key. The rows can have different cores but use one common odd prime $p$ per key.

\paragraph{Paths and offsets.}
Write $X,O,Y$ for the three consecutive branch vertices. In a row the lengths $x,y$ may first be interchanged as recorded in the table. Use the order $O,X,Y$ followed by five paths directed outwards. Their lengths and parents are
\[
\begin{array}{c|ccccc}
 &y&x&2&2&l\\\hline
t=0&X&X&Y&Y&O\\
t=1&X&Y&X&Y&O .
\end{array}
\]
Restore the original names after the construction, interchanging outer branches and their fixed paths when $t=1$ and the lengths were interchanged. A row may also specify reflection of the final offsets by $i\mapsto n-1-i$.

The core is a permutation of an initial interval starting at zero, with path lengths $(q,a,2,2,b)$. Complete the first path below zero. Its tip must be 0 and $q\le y+1$. For $y=q-1$ delete the tip, and for $y\ge q$ append $-1,\ldots,-(y-q)$, allowing an empty list. In either case translate by $y-q$ after all upper operations. A row of type U instead has $q=y$ fixed, with no tip restriction and no lower modification.

\paragraph{Two growing paths.}
Types L and H have $p=11$. They operate on the paths of lengths $l,x$ in that order for L, and $x,l$ for H. Call the target lengths in this order $D,E$. At the current maximum $z$ the two tips occupy $z-1,z$ in some order. Use the two-path table of Section~\ref{sec:adj-four-2}, with the first path in the shorter-path column regardless of the eventual lengths. Each repeat uses the next 22 positions, adds 20 and 2 edges respectively and restores both relative tip positions.

Append the specified two ending lists, adding the updated maximum to each entry. Together they must partition $1,\ldots,h$, where $h$ is their total size. Let $\alpha,\beta$ be the two prefix lengths including these endings but excluding repeats. The length tests are
\[
 j=(D-\alpha)/20\in\mathbb Z_{\ge0},\qquad R=E-\beta-2j\ge0 .
\]
Use $j$ repeats before the endings. The first path is complete and the second needs $R$ further edges. In types F and U there is no two-path operation, $a=x$ and the remaining length is $R=l-b\ge0$ on the middle leg.

\paragraph{Completing one path.}
For a consecutive completion the final tip is at the current maximum and the next $R$ integers suffice. A path already complete needs no further edge. The alternative, used only on the middle leg, requires its path to contain the edge with offsets $z-1,z$, where $z$ now denotes the maximum after the endings. Replace that edge by the following list translated by $z$, reversing if needed. The notation $[i,j]_\ast$ means all integers from $i$ to $j$ in order.
\[
\begin{array}{c|l}
p=3 & -1,8,7,6,9,10,11,12,3,4,5,2,1,0\\
p\ge5,\ d=0 &-1,[p-1,1]_\ast,[p+1,2p]_\ast,p,0\\
p\ge5,\ d=1 &-1,p-1,2p-1,2p,[p,2p-2]_\ast,[p-2,0]_\ast
\end{array}
\]
The number $w$ of internal entries is 12 for $p=3$ and $2p$ otherwise. They partition $1,\ldots,w$, with $w-1,w$ adjacent. Thus $R/w$ repetitions complete the path whenever $w\mid R$. Every later detour is a translate, possibly reversed, of the first. All added intervals are disjoint from those already used, so normalization gives a permutation.

\paragraph{Local arithmetic test.}
Test every core edge, both incoming joins and all edges of one two-path repeat when specified, and the ending lists from the same initial tips. Test one detour when specified, using the maximum after the endings with no repeats. Each repeat changes the upper positions by a multiple of $2p$, as do the detours. Hence the tests cover all later joins. Testing an unused operation or a subsequently deleted edge only strengthens the test.

After translation and any reflection, require each tested difference to have prime divisors only in $\{2,p\}$. For each such divisor $r$ of an edge difference with endpoint offset $i$, discard the starts $s\equiv-i\pmod r$. The union of the surviving start sets for the three rows must contain all classes modulo $2p$. The check uses the same start in all three rows. The rows are fixed before that start is chosen.

\paragraph{Small exterior minimum.}
For $4\le x<20$ use $x$ itself. Reduce $y$ to $y_0=y$ below 20 and otherwise to $20+((y-20)\bmod22)$. Reduce $l$ to $l_0=l$ below 70 and otherwise to $70+((l-70)\bmod22)$. The table uses the simultaneous representatives $x,y_0,l_0$. The following conditions are checked row by row.
\begin{itemize}
\item If $y_0\ge20$, no interchange or type U is used. Increasing $y$ by 22 adds consecutive edges at the lower end, or restores the previously tested tip before extending. Before reflection all old offsets shift by 22. For reflected rows $p=11$ is required. For $p\ne11$ the shift is common to all three unreflected rows and therefore preserves their union.
\item If $l_0\ge70$, require $p=11$ and exclude type L. The remaining length of the middle leg increases by 22, so the consecutive or detour completion extends. This also preserves the residue test under reflection. An interchange of $x,y$ when both are fixed has no effect on this argument.
\end{itemize}
There are $44(19+18+\cdots+12)=5,456$ keys per placement here.

\paragraph{Large exterior minimum.}
For $x\ge20$, put $i=\lfloor(x-20)/20\rfloor$. There are no interchanges or reflections in this range. The first path is checked at the numerical lower bound $y_0=20$, even when the representative of $x$ is larger. Increasing $y$ changes the translation in all three rows by the same amount.
\begin{itemize}
\item If $l<62+2i$, use type L at $x_0=20$. For $l\le60$ take $l_0=l$. Otherwise take $l_0=42+((l-42)\bmod20)$. Writing $l=l_0+20u$, one has $u\le i$ since $l\le60+2i$. Use $u$ additional repeats. Their cost on the $x$-path is $2u\le x-20$, and the rest is consecutive. This gives 29 keys.
\item If $l\ge62+2i$, use type H with $x_0=x-20i$ and $l_0=62+((l-2i-62)\bmod22)$. Then $l=l_0+2i+22v$ for $v\ge0$. The $i$ additional repeats supply $20i$ edges to the $x$-path and $2i$ to the middle leg. The remaining $22v$ edges are covered by its specified completion. This gives $10\cdot11=110$ keys.
\end{itemize}
The tables require an extendible completion whenever the outstanding length can increase, even if it is zero at the representative. These reductions account for all unbounded parameters.

\paragraph{Verification totals.}
The directory \texttt{anc/two\_fixed} contains both tables and the local verifier \texttt{verify.py}. Its counts by prime are
\[
\begin{array}{c|rrrrr|r}
 t\backslash p&3&5&7&11&13&\text{Total}\\\hline
 0&565&26&214&4755&35&5595\\
 1&369&71&114&5006&35&5595
\end{array}
\]
Thus 11,190 keys and 33,570 rows suffice. The separate program \texttt{expand.py} constructs full permutations for further checks. The local tests and the length reductions establish the result for every order.

\backmatter
\phantomsection
\addcontentsline{toc}{part}{Back matter}
\chapter*{Data, code and declarations}
\addcontentsline{toc}{chapter}{Data, code and declarations}
\section*{Data and code availability}
The computational supplement has Zenodo DOI \href{https://doi.org/10.5281/zenodo.25435849}{\texttt{10.5281/zenodo.25435849}}. It contains certificate data, verification programs, reference outputs and instructions for reproducing the finite checks. Download all nine archives, \texttt{UPG\_v2\_01.zip} through \texttt{UPG\_v2\_09.zip}, and extract their contents into the same directory, preserving the folder structure. After extraction, run \texttt{python3 integrity.py} before regenerating outputs. The root \texttt{README.txt} explains how to reproduce individual checks and the historical verification suite. The directory \texttt{anc} contains the current material, including the tables for Theorem~\ref{thm:adj-four} in \texttt{five\_leaf}, the host tests for Theorem~\ref{thm:even-middle-finite} in \texttt{even\_middle}, and the certificates for Sections~\ref{sec:partial-stars} and~\ref{ps:sec:secondgap} in \texttt{partial\_stars}. The directory \texttt{legacy} retains earlier certificate filenames for reproducibility. Use filenames to locate these records because section numbers have changed. The programs verify witnesses and finite coverage without requiring a new search for the original certificates.
\section*{Declaration of AI-assisted preparation}
Generative AI tools were used to assist with drafting, checking mathematical arguments, and preparing the verification program. The authors are responsible for independently reviewing and approving the mathematical content and computational evidence.

\clearpage
\phantomsection

\clearpage
\begingroup
\pdfbookmark[0]{About the monograph}{upg.closing-page}
\thispagestyle{empty}
\normalfont\normalsize
\noindent\begin{minipage}[c][0.94\textheight][s]{\textwidth}
\color{CoverInk}
\begin{center}
{\color{CoverTeal}\rule{0.88\textwidth}{1.1pt}}\par
\vspace{0.45cm}
{\small\sffamily\bfseries\color{CoverTeal}\MakeUppercase{About the monograph}}\par
\vspace{0.35cm}
{\fontsize{29}{34}\selectfont\bfseries Uniformly Prime Graphs}\par
\vspace{0.10cm}
{\fontsize{16}{20}\selectfont\itshape A Comprehensive Study}\par
\vspace{0.25cm}
{\color{CoverTeal}\rule{0.28\textwidth}{0.6pt}}\par
\end{center}
\vfill
\noindent\begin{minipage}{\textwidth}
\setlength{\parindent}{0pt}
\setlength{\parskip}{0.7em}
Uniform primality requires a single graph to admit a coprime labeling on every interval of consecutive positive integers of its order. This universal condition connects the structural theory of graphs with the arithmetic of integers, giving a common framework for graph construction, extremal density, and computational complexity.

This monograph develops a systematic theory of uniform primality through exact structural classifications, universal induced extensions, sharp augmentation results, and arithmetic extremal theorems. Its methods combine analytic number theory, combinatorial constructions, and independently verifiable finite certificates. Together, these results show how arithmetic constraints can govern both the structure and the density of graphs.
\end{minipage}
\vfill
\noindent\colorbox{CoverWash}{\begin{minipage}{\dimexpr\linewidth-2\fboxsep\relax}
\vspace{0.35cm}
\centering
{\sffamily\small\bfseries\color{CoverTeal} SHARP LEADING EDGE DENSITIES}\par
\vspace{0.28cm}
\begin{minipage}[t]{0.325\linewidth}
\centering
{\fontsize{23}{27}\selectfont $\displaystyle\frac{3}{\pi^2}$}\par
\vspace{0.15cm}
{\small Unrestricted\\and connected}
\end{minipage}\hfill
\begin{minipage}[t]{0.325\linewidth}
\centering
{\fontsize{23}{27}\selectfont $\displaystyle\frac{2}{\pi^2}$}\par
\vspace{0.15cm}
{\small Bipartite\\and triangle-free}
\end{minipage}\hfill
\begin{minipage}[t]{0.325\linewidth}
\centering
{\fontsize{23}{27}\selectfont $\displaystyle\frac{83}{32\pi^2}$}\par
\vspace{0.15cm}
{\small $K_4$-free}
\end{minipage}\par
\vspace{0.25cm}
{\small\itshape Limiting maximum edge counts divided by the square of the graph order.}\par
\vspace{0.25cm}
\end{minipage}}
\vfill
\noindent{\color{CoverTeal}\rule{\linewidth}{0.6pt}}\par
\vspace{0.30cm}
{\small\sffamily\bfseries\color{CoverTeal}\MakeUppercase{Authors and correspondence}}\par
\vspace{0.35cm}
\noindent\begin{minipage}[t]{0.47\linewidth}
{\large\bfseries Jing Zhang}\par
\vspace{0.12cm}
Department of Mathematics\par
Governors State University\par
University Park, Illinois 60484\par
USA\par
\vspace{0.13cm}
{\small\color{CoverTeal}\href{mailto:jzhang@govst.edu}{\texttt{jzhang@govst.edu}}}
\end{minipage}\hfill
\begin{minipage}[t]{0.47\linewidth}
{\large\bfseries Yuan Li}\par
\vspace{0.12cm}
Department of Mathematics\par
Winston-Salem State University\par
Winston-Salem, North Carolina 27110\par
USA\par
\vspace{0.13cm}
{\small\color{CoverTeal}\href{mailto:liyu@wssu.edu}{\texttt{liyu@wssu.edu}}}
\end{minipage}
\vfill
\begin{center}
{\small\color{CoverInk} 2020 Mathematics Subject Classification:}\par
{\small 05C78, 05C05, 05C35, 05C38, 11A05, 11N35, 11N36}\par
\vspace{0.24cm}
{\color{CoverTeal}\rule{0.88\textwidth}{1.1pt}}\par
\end{center}
\end{minipage}
\endgroup

\addcontentsline{toc}{chapter}{References}
\begin{thebibliography}{99}

\bibitem{cat:AbughneimAbughazaleh2024}
O. A. Abughneim and B. Abughazaleh,
\emph{On $k$-prime graphs},
Open Mathematics \textbf{22} (2024), article 20240097.
\newblock doi:10.1515/math-2024-0097.

\bibitem{AbuGhneimAbughazaleh2027}
O. A. AbuGhneim and B. Abughazaleh,
\emph{Explicit prime labelings for families of unicyclic graphs with star and path attachments},
J. Nigerian Soc. Phys. Sci. \textbf{9} (2027), no. 1, Article 3683,
doi: 10.46481/jnsps.2027.3683.

\bibitem{AharoniLinial1986}
R. Aharoni and N. Linial,
\emph{Minimal non-two-colorable hypergraphs and minimal unsatisfiable formulas},
J. Combin. Theory Ser. A \textbf{43} (1986), 196--204.

\bibitem{ArockiamaryVijayalakshmi2019}
S. T. Arockiamary and G. Vijayalakshmi,
\emph{$k$-Prime labeling of certain cycle connected graphs},
Malaya J. Mat. \textbf{S(1)} (2019), 280--283.
\newblock doi:10.26637/MJM0S01/0052.

\bibitem{ArockiamaryVijayalakshmi2020Paths}
S. Teresa Arockiamary and G. Vijayalakshmi,
\emph{$k$-Prime labeling of one point union of path graph}, Procedia Computer Science \textbf{172} (2020), 649--654, doi:10.1016/j.procs.2020.05.084.

\bibitem{ArockiamaryVijayalakshmi2023Snakes}
S. Teresa Arockiamary and G. Vijayalakshmi,
\emph{Vertex $k$-Prime Labeling of Cyclic Snakes}, Communications in Mathematics and Applications \textbf{14} (2023), 9--20.

\bibitem{ArockiamaryVijayalakshmi2023Theta}
S. T. Arockiamary and G. Vijayalakshmi,
\emph{Vertex $k$-prime labeling of theta graphs},
Indian Journal of Science and Technology \textbf{16} (2023), 2008--2015.

\bibitem{ArockiamaryVijayalakshmi2025Paths}
S. Teresa Arockiamary and P. Vijayalakshmi,
\emph{A comparative study on prime and vertex $k$-prime labeling of one point union of path graphs}, TWMS Journal of Applied and Engineering Mathematics \textbf{15} (2025), 2398--2405.

\bibitem{AsplundFox2019}
J. Asplund and N. B. Fox,
\emph{Minimum coprime labelings for operations on graphs}, Integers \textbf{19} (2019), A24.

\bibitem{BakerHarmanPintz2001}
R. C. Baker, G. Harman and J. Pintz,
\emph{The difference between consecutive primes, II},
Proc. London Math. Soc. \textbf{83} (2001), 532--562.
\newblock doi:10.1112/plms/83.3.532.

\bibitem{Banerjee2025}
S. Banerjee, \emph{On structural properties and adjacency spectrum of coprime graph of integers}, arXiv:2506.10583v2 (2025).

\bibitem{BaniMostafaGhorbani2021}
M. H. Bani Mostafa A. and E. Ghorbani,
\emph{Hamiltonicity of a coprime graph},
Graphs Combin. \textbf{37} (2021), 2387--2395.
\newblock doi:10.1007/s00373-021-02362-1; arXiv:2005.06308.

\bibitem{BattaHajdu2026}
G. Batta and L. Hajdu, \emph{Minimal common factor graphs containing all graphs of order $k$}, Discrete Math. \textbf{349} (2026), Article 114974.
\newblock doi:10.1016/j.disc.2025.114974.

\bibitem{BediOllisRamesh2023}
A. Bedi, M. A. Ollis and S. Ramesh,
\emph{On prime labelings of uniform cycle snake graphs},
The Pump Journal of Undergraduate Research \textbf{6} (2023), 151--171.

\bibitem{BennettEnglishTalandaFisher2019}
P. Bennett, S. English and M. Talanda-Fisher,
\emph{Weighted Tur\'an problems with applications},
Discrete Math. \textbf{342} (2019), 2165--2172.

\bibitem{BerkoveBrilleslyper2022}
E. Berkove and M. Brilleslyper,
\emph{Subgraphs of coprime graphs on sets of consecutive integers},
Integers \textbf{22} (2022), article A47.

\bibitem{BerlinerEtAl2016}
A. H. Berliner, N. Dean, J. Hook, A. Marr, A. Mbirika and C. D. McBee,
\emph{Coprime and prime labelings of graphs},
J. Integer Seq. \textbf{19} (2016), Article 16.5.8.

\bibitem{BloomGolomb1977}
G. S. Bloom and S. W. Golomb,
\emph{Applications of numbered undirected graphs},
Proc. IEEE \textbf{65} (1977), 562--570.
\newblock doi:10.1109/PROC.1977.10517.

\bibitem{BlumensathGradel2000}
A. Blumensath and E. Gr\"adel,
Automatic structures,
\emph{Proceedings of the 15th Annual IEEE Symposium on Logic in Computer Science},
IEEE Computer Society, 2000, 51--62.

\bibitem{BollobasErdosStraus1974}
B. Bollob\'as, P. Erd\H{o}s and E. G. Straus,
Complete subgraphs of chromatic graphs and hypergraphs,
\emph{Utilitas Mathematica} \textbf{6} (1974), 343--347.

\bibitem{BohmanPeng2022}
T. Bohman and F. Peng, \emph{Coprime mappings and lonely runners}, Mathematika \textbf{68} (2022), 784--804. \newblock doi:10.1112/mtk.12131.

\bibitem{tree:Brauer1941}
A. Brauer,
\emph{On a property of $k$ consecutive integers},
Bull. Amer. Math. Soc. \textbf{47} (1941), 328--331.

\bibitem{CarterFox2022}
H. Carter and N. B. Fox,
\emph{Odd prime graph labelings},
arXiv:2208.08488 (2022), preprint.

\bibitem{Chang2014}
J. Chang,
\emph{Every complete binary tree is prime},
Int. J. Comput. Appl. \textbf{106} (2014), no.~14, 1--5.
\newblock doi:10.5120/18585-9909.

\bibitem{ChaurasiyaEtAl2021Note}
M. Chaurasiya, A. Limda, N. Parmar and M. Rupani,
\emph{Note on $k$-prime labeling of some graphs},
Iconic Research and Engineering Journals \textbf{4} (2021), no.~12, 9--11.

\bibitem{ChaurasiyaEtAl2021Study}
M. Chaurasiya, D. Zala, N. Chotaliya and M. Rupani,
\emph{Study on $k$-prime labeling of some graphs},
International Journal of All Research Education and Scientific Methods \textbf{9} (2021), no.~1, 1441--1444.

\bibitem{Chellali2006Cactus} M. Chellali, Bounds on the 2-domination number in cactus graphs, \emph{Opuscula Math.} \textbf{26} (2006), no. 1, 5--12.
\bibitem{ChenChangHuang1997} J.-J. Chen, G. J. Chang and K.-C. Huang, Integral distance graphs, \emph{J. Graph Theory} \textbf{25} (1997), 287--294.

\bibitem{DiefenderferEtAl2015}
N. Diefenderfer, M. Hastings, L. N. Heath, H. Prawzinsky, B. Preston, E. White and A. Whittemore,
Prime vertex labelings of families of unicyclic graphs,
\emph{Rose-Hulman Undergraduate Mathematics Journal} \textbf{16} (2015), no.~1, Article 14.

\bibitem{DiefenderferEtAl2016}
N. Diefenderfer, D. C. Ernst, M. G. Hastings, L. N. Heath, H. Prawzinsky, B. Preston, J. Rushall, E. White and A. Whittemore,
Prime vertex labelings of several families of graphs,
\emph{Involve} \textbf{9} (2016), 667--688, doi:10.2140/involve.2016.9.667.

\bibitem{DuXiDengMa2026}
Z. Du, W. Xi, Z. Deng and L. Ma, \emph{Prime certificates for exact vertex-coprime Ramsey numbers}, arXiv:2605.26815v2 (2026).

\bibitem{Dusart2010}
P. Dusart,
\emph{Estimates of some functions over primes without R.H.},
arXiv:1002.0442 (2010), Proposition 6.8.

\bibitem{Eberl2024}
M. Eberl, \emph{Concrete bounds for Chebyshev's prime counting functions},
Archive of Formal Proofs (2024), entry \texttt{Chebyshev\_Prime\_Bounds}.

\bibitem{Erdos1959GraphProbability}
P. Erd\H{o}s, \emph{Graph theory and probability},
Canad. J. Math. \textbf{11} (1959), 34--38,
\href{https://doi.org/10.4153/CJM-1959-003-9}{doi:10.4153/CJM-1959-003-9}.

\bibitem{ErdosSelfridge1971}
P. Erd\H{o}s and J. L. Selfridge, \emph{Complete prime subsets of consecutive integers}, Proceedings of the Manitoba Conference on Numerical Mathematics, University of Manitoba, Winnipeg, 1971, pp.~1--14.

\bibitem{ErdosRichards1977}
P. Erd\H{o}s and I. Richards, \emph{Density functions for prime and relatively prime numbers}, Monatsh. Math. \textbf{83} (1977), 99--112.

\bibitem{ErdosSarkozy1993}
P. Erd\H{o}s and A. S\'ark\H{o}zy, \emph{On sets of coprime integers in intervals}, Hardy--Ramanujan J. \textbf{16} (1993), 1--20.

\bibitem{FioriKadiriSwidinsky2023}
A. Fiori, H. Kadiri and J. Swidinsky,
Sharper bounds for the error term in the prime number theorem,
\emph{Research in Number Theory} \textbf{9} (2023), Article 63.

\bibitem{FordGreenKonyaginMaynardTao2018}
K. Ford, B. Green, S. Konyagin, J. Maynard and T. Tao,
\emph{Long gaps between primes},
J. Amer. Math. Soc. \textbf{31} (2018), 65--105.
\newblock doi:10.1090/jams/876.

\bibitem{FordSieve2023}
K. Ford, \emph{Sieve Methods}, Spring 2023 lecture notes, Theorem~3.6,
\newblock \texttt{ford126.web.illinois.edu/sieve2023.pdf}.

\bibitem{FordAnatomy2025}
K. Ford, \emph{Anatomy of Integers and Random Permutations}, course lecture notes, 2025.

\bibitem{FoxSpaeth2026}
N. B. Fox and J. Spaeth,
\emph{Total prime labelings of various graphs},
arXiv:2601.14535 (2026), preprint.

\bibitem{FuHuang1994}
H.-L. Fu and K.-C. Huang,
\emph{On prime labellings},
Discrete Math. \textbf{127} (1994), 181--186.
\newblock doi:10.1016/0012-365X(92)00477-9.

\bibitem{uni:Gallian} J. A. Gallian, A dynamic survey of graph labeling, \emph{Electron. J. Combin.}, Dynamic Survey DS6, 29th ed. (2026).

\bibitem{deHaanKanjSzeider2017}
R. de Haan, I. Kanj and S. Szeider, \emph{On the parameterized complexity of finding small unsatisfiable subsets of CNF formulas and CSP instances}, ACM Trans. Comput. Logic \textbf{18} (2017), no.~3, 1--46. \href{https://doi.org/10.1145/3091528}{doi:10.1145/3091528}.

\bibitem{ImpagliazzoPaturiZane2001}
R. Impagliazzo, R. Paturi and F. Zane, \emph{Which problems have strongly exponential complexity?}, J. Comput. System Sci. \textbf{63} (2001), 512--530. \href{https://doi.org/10.1006/jcss.2001.1774}{doi:10.1006/jcss.2001.1774}.

\bibitem{GareyJohnsonStockmeyer1976}
M. R. Garey, D. S. Johnson and L. Stockmeyer,
\emph{Some simplified NP-complete graph problems},
Theoret. Comput. Sci. \textbf{1} (1976), 237--267.

\bibitem{tree:GhorpadeRam2012}
S. R. Ghorpade and S. Ram,
\emph{Arithmetic progressions in a unique factorization domain},
Acta Arith. \textbf{154} (2012), no.~2, 161--170.
\newblock doi:10.4064/aa154-2-4.

\bibitem{Gorodetsky2026}
O. Gorodetsky, \emph{A Kubilius model for sieve-theoretic sequences}, Anal. Math. \textbf{52} (2026), 999--1022.
\newblock doi:10.1007/s10476-026-00178-w.

\bibitem{HalberstamRichert1974}
H. Halberstam and H. E. Richert,
\emph{Sieve Methods}, London Mathematical Society Monographs, no.~4,
Academic Press, London, 1974.

\bibitem{HausmanShapiro1973}
M. Hausman and H. N. Shapiro,
\emph{On the mean square distribution of primitive roots of unity},
Comm. Pure Appl. Math. \textbf{26} (1973), 539--547.

\bibitem{uni:Haxell} P. Haxell, O. Pikhurko and A. Taraz, Primality of trees, \emph{J. Combin.} \textbf{2} (2011), 481--500.


\bibitem{BresarZmazek2003}
B.~Bre\v{s}ar and B.~Zmazek, On the independence graph of a graph,
\emph{Discrete Math.} \textbf{272} (2003), 263--268.

\bibitem{HellYuZhou1994}
P.~Hell, X.~Yu and H.~Zhou, Independence ratios of graph powers,
\emph{Discrete Math.} \textbf{127} (1994), 213--220.

\bibitem{HagauerKlavzar1996}
J.~Hagauer and S.~Klav\v{z}ar, On independence numbers of the Cartesian product of graphs,
\emph{Ars Combin.} \textbf{43} (1996), 149--157.

\bibitem{Hart1976Cube}
S. Hart,
\emph{A note on the edges of the $n$-cube},
Discrete Math. \textbf{14} (1976), 157--163.

\bibitem{HildebrandTenenbaum1993}
A. Hildebrand and G. Tenenbaum,
\emph{Integers without large prime factors},
J. Th\'eor. Nombres Bordeaux \textbf{5} (1993), 411--484.

\bibitem{cat:Ho2026}
D. D. Ho,
\emph{Prime labelings of trees},
arXiv:2610.02271v2 (October 5, 2026), preprint, 323 pp.

\bibitem{Iwaniec1978}
H. Iwaniec, \emph{On the problem of Jacobsthal},
Demonstratio Math. \textbf{11} (1978), 225--231.
\newblock doi:10.1515/dema-1978-0121.

\bibitem{DingLubetzkyPeres2014}
J. Ding, E. Lubetzky and Y. Peres,
Anatomy of the giant component: the strictly supercritical regime,
European Journal of Combinatorics \textbf{35} (2014), 155--168.
\newblock doi:10.1016/j.ejc.2013.06.004.

\bibitem{PittelSpencerWormald1996}
B. Pittel, J. Spencer and N. Wormald,
Sudden emergence of a giant $k$-core in a random graph,
Journal of Combinatorial Theory, Series B \textbf{67} (1996), 111--151.
\newblock doi:10.1006/jctb.1996.0036.

\bibitem{JansonLuczakRucinski2000}
S. Janson, T. \L uczak and A. Ruci\'nski,
\emph{Random Graphs}, Wiley, New York, 2000.
\newblock doi:10.1002/9781118032718.

\bibitem{KangMaharaj2010} J.-H. Kang and H. Maharaj, Distance graphs from $p$-adic norms, \emph{Integers} \textbf{10} (2010), 379--392.

\bibitem{Kanold1967}
H.-J. Kanold,
\emph{\"Uber eine zahlentheoretische Funktion von Jacobsthal},
Math. Ann. \textbf{170} (1967), 314--326.

\bibitem{KemnitzKolberg1998} A. Kemnitz and H. Kolberg, Coloring of integer distance graphs, \emph{Discrete Math.} \textbf{191} (1998), 113--123.

\bibitem{ImrichLipovecPeterinZigert2007}
W. Imrich, A. Lipovec, I. Peterin and P. \v{Z}igert, Fast recognition of classes of almost-median graphs,
\emph{Discrete Math.} \textbf{307} (2007), 464--471.
\newblock doi:10.1016/j.disc.2006.07.011.

\bibitem{CubicalDimensions1988}
F. Harary, \emph{Cubical graphs and cubical dimensions}, Comput. Math. Appl. \textbf{15} (1988), 271--275. doi:10.1016/0898-1221(88)90212-X.

\bibitem{KlavzarPeterin2005}
S. Klav\v{z}ar and I. Peterin, Characterizing subgraphs of Hamming graphs,
\emph{J. Graph Theory} \textbf{49} (2005), 302--312.
\newblock doi:10.1002/jgt.20084.

\bibitem{KomarullahEtAl2026}
H. Komarullah, K. Wijaya, N. Hidayat and V. H. Krisnawati,
\emph{On the minimum coprime number of some graphs},
Science and Technology Indonesia \textbf{11} (2026), 1300--1310.
\newblock doi:10.26554/sti.2026.11.4.1300-1310.

\bibitem{Kullmann2011}
O. Kullmann,
\emph{Constraint satisfaction problems in clausal form I: Autarkies and deficiency},
Fundamenta Informaticae \textbf{109} (2011), no.~1, doi:10.3233/FI-2011-428.

\bibitem{KuoFu2010}
J. Kuo and H.-L. Fu, \emph{On near relative prime number in a sequence of positive integers}, Taiwanese J. Math. \textbf{14} (2010), 123--129.
\newblock doi:10.11650/twjm/1500405731.

\bibitem{Lee2020Minimum}
C. Lee, \emph{Minimum Coprime Graph Labelings}, J. Integer Seq. \textbf{23} (2020), Article 20.11.4.

\bibitem{BatageljZaversnik2003} V. Batagelj and M. Zaver\v{s}nik, An $O(m)$ algorithm for cores decomposition of networks, arXiv:cs/0310049 (2003).

\bibitem{McNew2020}
N. McNew, \emph{Primitive and geometric-progression-free sets without large gaps}, Acta Arith. \textbf{192} (2020), 95--104.
\newblock doi:10.4064/aa180921-4-2.

\bibitem{MontgomeryVaughan1986}
H. L. Montgomery and R. C. Vaughan,
\emph{On the distribution of reduced residues},
Ann. of Math. \textbf{123} (1986), 311--333.

\bibitem{MontgomeryVaughan2026}
H. L. Montgomery and R. C. Vaughan,
\emph{Multiplicative Number Theory II: Primes and Sieves},
Cambridge University Press, Cambridge, 2026.

\bibitem{Nagura1952}
J. Nagura,
\emph{On the interval containing at least one prime number},
Proc. Japan Acad. \textbf{28} (1952), 177--181.
\newblock doi:10.3792/pja/1195570997.

\bibitem{OpenAIJacobsthal2026}
OpenAI, \emph{A quadratic bound for Jacobsthal's function},
OpenAI Math Release preprint, September 25, 2026 (openai/math repository).

\bibitem{PatelVasava2022}
S. K. Patel and J. B. Vasava,
\emph{On prime labeling of union of tadpole graphs},
Comment. Math. Univ. Carolin. \textbf{63} (2022), 33--50.
\newblock doi:10.14712/1213-7243.2022.009.

\bibitem{Pikhurko2007}
O. Pikhurko,
\emph{Trees are almost prime},
Discrete Math. \textbf{307} (2007), 1455--1462.
\newblock doi:10.1016/j.disc.2005.11.083.

\bibitem{tree:Pillai1940}
S. S. Pillai,
\emph{On $m$ consecutive integers---I},
Proc. Indian Acad. Sci., Sect. A \textbf{11} (1940), 6--12.

\bibitem{PomeranceSelfridge1980}
C. Pomerance and J. L. Selfridge, \emph{Proof of D. J. Newman's coprime mapping conjecture}, Mathematika \textbf{27} (1980), 69--83.
\newblock doi:10.1112/S0025579300009955.

\bibitem{Pomerance2022}
C. Pomerance, \emph{Coprime matchings}, Integers \textbf{22} (2022), article A2.

\bibitem{cat:RobertsonSmall2009}
L. Robertson and B. Small,
\emph{On Newman's conjecture and prime trees},
Integers \textbf{9} (2009), 117--128.
\newblock doi:10.1515/INTEG.2009.011.

\bibitem{Reitwiesner1960}
G. W. Reitwiesner, Binary arithmetic, \emph{Advances in Computers} \textbf{1} (1960), 231--308.
\newblock doi:10.1016/S0065-2458(08)60610-5.

\bibitem{Rosa1967}
A. Rosa,
\emph{On certain valuations of the vertices of a graph},
Theory of Graphs (International Symposium, Rome, 1966), Gordon and Breach and Dunod, 1967, pp.~349--355.

\bibitem{tree:RosserSchoenfeld1962}
J. B. Rosser and L. Schoenfeld,
\emph{Approximate formulas for some functions of prime numbers},
Illinois J. Math. \textbf{6} (1962), 64--94.

\bibitem{Sarkozy1999}
G. N. S\'ark\"ozy,
\emph{Complete tripartite subgraphs in the coprime graph of integers},
Discrete Math. \textbf{202} (1999), 227--238.

\bibitem{Scheffler1990Pathwidth}
P. Scheffler,
\emph{A linear algorithm for the pathwidth of trees},
in R. Bodendiek and R. Henn (eds.), \emph{Topics in Combinatorics and Graph Theory}, Physica-Verlag, Heidelberg, 1990, 613--620.

\bibitem{uni:Schroeder} J. Z. Schroeder, A 2-regular graph has a prime labeling if and only if it has at most one odd component, \emph{J. Combin.} \textbf{12} (2021), 379--388.

\bibitem{SchroederCorrection2024}
J. Z. Schroeder,
\emph{Correction to A 2-regular graph has a prime labeling if and only if it has at most one odd component},
J. Combin. \textbf{15} (2024), 135--137.

\bibitem{SeoudYoussef1999}
M. A. Seoud and M. Z. Youssef, \emph{On prime labeling of graphs}, Congressus Numerantium \textbf{141} (1999), 203--215.

\bibitem{Razborov2008TriangleDensity}
A. A. Razborov, On the minimal density of triangles in graphs, \emph{Combin. Probab. Comput.} \textbf{17} (2008), 603--618. doi:10.1017/S0963548308009085.

\bibitem{Tokushige2022}
N. Tokushige,
\emph{Application of hypergraph Hoffman's bound to intersecting families},
Algebraic Combinatorics \textbf{5} (2022), 537--557.
doi:10.5802/alco.222.

\bibitem{TonapiPaquin2026}
A. Tonapi and D. Paquin,
\emph{On coprime-preserving transformations and dynamic coprime labeling},
arXiv:2603.22552 (2026), preprint.

\bibitem{ToutDabboucyHowalla1982}
A. Tout, A. N. Dabboucy and K. Howalla,
\emph{Prime labeling of graphs},
Nat. Acad. Sci. Lett. \textbf{5} (1982), 365--368.

\bibitem{tree:VaidyaPrajapati2011}
S. K. Vaidya and U. M. Prajapati,
\emph{Some results on prime and $k$-prime labeling},
J. Math. Res. \textbf{3} (2011), no.~1, 66--75.
\newblock doi:10.5539/jmr.v3n1p66.

\bibitem{VijayalakshmiArockiamary2021Operations}
G. Vijayalakshmi and S. T. Arockiamary,
\emph{Some results on $k$-prime labeling of graphs on graph operations}, Advances and Applications in Mathematical Sciences \textbf{21} (2021), 283--298.

\bibitem{XueLiuLiu2024} J. Xue, R. Liu and P. Liu, Independence number and spectral radius of cactus graphs, \emph{Discrete Appl. Math.} \textbf{351} (2024), 81--93.
\bibitem{YoussefElsakhawi2007}
M. Z. Youssef and E. A. Elsakhawi, \emph{Some Properties of Prime Graphs}, Ars Combinatoria \textbf{84} (2007), 129--140.

\bibitem{YoussefAlmoreed2020}
M. Z. Youssef and Z. S. Almoreed,
\emph{On odd prime labeling of graphs},
Open J. Discrete Appl. Math. \textbf{3} (2020), no.~3, 33--40.
\newblock doi:10.30538/psrp-odam2020.0041.

\bibitem{tree:II385}
J. Zhang and Y. Li, \emph{Uniform prime labeling trees II}, submitted to \emph{Congressus Numerantium}, 2026.

\bibitem{SunTrees2026}
A. Sun, \emph{Two questions on uniform prime labelings of trees}, personal communication with accompanying manuscript, December 2026.

\bibitem{tree:ZhangLi2026}
J. Zhang and Y. Li,
\emph{Uniform prime labeling trees},
Congressus Numerantium \textbf{238} (2026), 93--112.
\newblock DOI: \texttt{10.61091/cn238-04}.

\bibitem{ZhangLiImplications2026}
J. Zhang and Y. Li, \emph{Universal implications among $k$-prime graph labelings}, arXiv:2611.29669 (2026), \texttt{https://arxiv.org/abs/2611.29669}.

\bibitem{Friedman2008}
J. Friedman, \emph{A proof of Alon's second eigenvalue conjecture and related problems}, Mem. Amer. Math. Soc. \textbf{195} (2008), no. 910; arXiv:cs/0405020.

\bibitem{SauerSpencer1978}
N. Sauer and J. Spencer, \emph{Edge disjoint placement of graphs}, J. Combin. Theory Ser. B \textbf{25} (1978), 295--302. doi:10.1016/0095-8956(78)90005-9.

\bibitem{AlonNenadov2019}
N. Alon and R. Nenadov, \emph{Optimal induced universal graphs for bounded-degree graphs}, Math. Proc. Cambridge Philos. Soc. \textbf{166} (2019), 61--74. doi:10.1017/S0305004117000706.

\bibitem{UPGAlonSpencer}
N. Alon and J. H. Spencer, \emph{The Probabilistic Method}, 4th ed., Wiley, 2016.

\bibitem{McDiarmid1989}
C. McDiarmid, \emph{On the method of bounded differences}, in J. Siemons (ed.), Surveys in Combinatorics, 1989, London Mathematical Society Lecture Note Series 141, Cambridge University Press, Cambridge, 1989, pp.~148--188. \newblock doi:10.1017/CBO9781107359949.008.


\bibitem{KarpSipser1981}
R. M. Karp and M. Sipser, \emph{Maximum matchings in sparse random graphs}, Proceedings of the 22nd Annual Symposium on Foundations of Computer Science, IEEE, 1981, pp.~364--375.

\bibitem{AronsonFriezePittel1998}
J. Aronson, A. Frieze and B. G. Pittel, \emph{Maximum matchings in sparse random graphs: Karp--Sipser revisited}, Random Structures Algorithms \textbf{12} (1998), 111--177.

\bibitem{BauerGolinelli2001}
M. Bauer and O. Golinelli, \emph{Core percolation in random graphs: a critical phenomena analysis}, European Physical Journal B \textbf{24} (2001), 339--352. \newblock arXiv:cond-mat/0102011.

\bibitem{GamarnikNowickiSwirszcz2006}
D. Gamarnik, T. Nowicki and G. Swirszcz, \emph{Maximum weight independent sets and matchings in sparse random graphs: exact results using the local weak convergence method}, Random Structures Algorithms \textbf{28} (2006), 76--106. \newblock doi:10.1002/rsa.20072.


\bibitem{ScheinermanUllman1997}
E. R. Scheinerman and D. H. Ullman, \emph{Fractional Graph Theory: A Rational Approach to the Theory of Graphs}, Wiley, New York, 1997 (Dover reprint, 2011).

\bibitem{Harary1988Cubical}
F. Harary, F. Harary, \emph{Cubical graphs and cubical dimensions}, Comput. Math. Appl. \textbf{15} (1988), 271--275. \href{https://doi.org/10.1016/0898-1221(88)90212-X}{doi:10.1016/0898-1221(88)90212-X}.

\bibitem{BhattChungLeightonRosenberg1992}
S. N. Bhatt, F. R. K. Chung, F. T. Leighton and A. L. Rosenberg, \emph{Efficient embeddings of trees in hypercubes}, SIAM J. Comput. \textbf{21} (1992), 151--162. \href{https://doi.org/10.1137/0221012}{doi:10.1137/0221012}.

\bibitem{Mekis2010Product}
G. Meki\v{s}, \emph{Lower bounds for the domination number and the total domination number of direct product graphs}, Discrete Math. \textbf{310} (2010), 3310--3317. \href{https://doi.org/10.1016/j.disc.2010.07.015}{doi:10.1016/j.disc.2010.07.015}.

\bibitem{DefantIyer2018Product}
C. Defant and S. Iyer, \emph{Domination and upper domination of direct product graphs}, Discrete Math. \textbf{341} (2018), 2742--2752. \href{https://doi.org/10.1016/j.disc.2018.06.031}{doi:10.1016/j.disc.2018.06.031}.

\bibitem{AquilaUnitary}
W. Aquila, Jacobsthal's function and domination in unitary Cayley graphs, preprint, Theorem~1.2, \url{https://hexagonmath.org/pdf/2612.00735v1}.

\bibitem{Vemuri2020Product}
H. Vemuri, \emph{Domination in direct products of complete graphs}, Discrete Appl. Math. \textbf{285} (2020), 473--482. \href{https://doi.org/10.1016/j.dam.2020.06.015}{doi:10.1016/j.dam.2020.06.015}; \href{https://arxiv.org/abs/1908.02445}{arXiv:1908.02445}.

\bibitem{ChatterjeeVaradhan2011}
S. Chatterjee and S. R. S. Varadhan,
\emph{The large deviation principle for the Erd\H{o}s--R\'enyi random graph},
European J. Combin. \textbf{32} (2011), 1000--1017.
\newblock doi:10.1016/j.ejc.2011.03.014.

\bibitem{SaxtonThomason2015}
D. Saxton and A. Thomason, \emph{Hypergraph containers},
Invent. Math. \textbf{201} (2015), 925--992.
\newblock doi:10.1007/s00222-014-0562-8.

\bibitem{Fox2011Removal}
J. Fox, \emph{A new proof of the graph removal lemma},
Ann. of Math. \textbf{174} (2011), 561--579.
\newblock doi:10.4007/annals.2011.174.1.17.

\bibitem{GyoryHajduTijdeman2014}
K. Gy\H{o}ry, L. Hajdu and R. Tijdeman, \emph{Representation of finite graphs as difference graphs of $S$-units, I}, J. Combin. Theory Ser. A \textbf{127} (2014), 314--335. doi:10.1016/j.jcta.2014.07.001.

\bibitem{DingOporowski1995}
G. Ding and B. Oporowski, \emph{Some results on tree decomposition of graphs}, J. Graph Theory \textbf{20} (1995), 481--499. doi:10.1002/jgt.3190200412.

\bibitem{Tijdeman1974SmoothGaps}
R. Tijdeman, \emph{On the maximal distance between integers composed of small primes}, Compos. Math. \textbf{28} (1974), 159--162.
\newblock \url{https://www.numdam.org/item/CM_1974__28_2_159_0/}.

\bibitem{Wood2026Pathwidth}
D. R. Wood, \emph{Tree-partitions of graphs with given pathwidth}, preprint, 2026.
\newblock arXiv:2605.27780.

\bibitem{Wood2009}
D. R. Wood, \emph{On tree-partition-width}, European J. Combin. \textbf{30} (2009), 1245--1253. doi:10.1016/j.ejc.2008.11.010.

\bibitem{BeukersSchlickewei1996}
F. Beukers and H. P. Schlickewei, \emph{The equation $x+y=1$ in finitely generated groups}, Acta Arith. \textbf{78} (1996), 189--199.

\bibitem{LovaszSzegedy2010Decorated}
L. Lov\'asz and B. Szegedy, \emph{Limits of compact decorated graphs}, arXiv:1010.5155 (2010).

\bibitem{CoprimeQuantumChain2017}
G. Mussardo, G. Giudici and J. Viti, \emph{The coprime quantum chain}, J. Stat. Mech. (2017), 033104; Appendix C by D. Zagier, \emph{Eigenvalues of the coprimality matrix}, pp. 51--66. doi:10.1088/1742-5468/aa5bb4.

\bibitem{Janson2013Graphons}
S. Janson, \emph{Graphons, cut norm and distance, couplings and rearrangements}, New York J. Math. Monographs \textbf{4} (2013).

\bibitem{Hu2014Pairwise}
J. Hu, \emph{Pairwise relative primality of positive integers}, arXiv:1406.3113 (2014).

\bibitem{AriasHeyman2015}
J. Arias de Reyna and R. Heyman, \emph{Counting tuples restricted by pairwise coprimality conditions}, J. Integer Seq. \textbf{18} (2015), Article 15.10.4.

\bibitem{Toth2024CoprimeTuples}
L. T\'oth, \emph{On the asymptotic density of $k$-tuples of positive integers with pairwise non-coprime components}, J. Integer Seq. \textbf{27} (2024), Article 24.8.5.

\end{thebibliography}
\end{document}